% This is the main file. It is in plain TeX.

\input mine.tex

\newcentury
\psgreek
\magnification=1300
\baselineskip 15pt plus0.2pt minus0.2pt
\hsize = 13.5cm
\vsize = 18.3cm
\hoffset = -0.3cm
\voffset = 0cm

%--------------------------------------------------------------------

% general maths

\def\theorem#1. {\bigskip\goodbreak\mark{{\smallit Theorem #1}}\f{\mildbf Theorem #1. }}
\def\defn{\smallskip\par\medskip\goodbreak\f{\mildbf Def$^{\bold n}$.} }

\hyphenation{abel-ian}

\def\*{^\dagger}

\def\apart{\mathrel{\kern1pt\parallel\kern-6.5pt=}}

\def\g{\!>\!} \def\l{\!<\!} 
\def\sm{\!\setminus\!}

\def\floor#1{\lfloor #1 \rfloor}
\def\medfloor#1{\bigl\lfloor #1\bigr\rfloor}

\ifx\proofisdefined\relax\def\local{\ignore}\else\def\local{}\fi

%---------------------------------------------------------------

% definitions for constructive analysis

\def\rat#1{[#1]}
\def\medrat#1{\bigl[#1\bigr]}

\def\simapart{\mathrel{\kern1.5pt\parallel\kern-6.5pt\sim}}
\def\lessdot{\mathrel{<\kern-6pt\cdot}}

\def\subsetll{\mathrel{\subset\kern-7pt\cdot}}

\def\oag#1{({\R#1,}\,\allowbreak{=#1,}\,\allowbreak{\apart#1,}\,
\allowbreak{<#1,}\,\allowbreak{\le#1,}\,\allowbreak {0#1,}\,
\allowbreak {+#1,}\,\allowbreak{-#1})}

\thinmuskip = 3mu plus 2mu %*** replaces standard \thinmuskip = 3mu

\def\orf#1{({\R#1,}\,\allowbreak{=#1,}\,\allowbreak{\apart#1,}\,\allowbreak
{<#1,}\,\allowbreak{\le#1,}\,\allowbreak{0#1,}\,\allowbreak{1#1,}\,\allowbreak
{+#1,}\,\allowbreak{-#1,}\,\allowbreak{\times#1})}

\def\iso{\cong}

\hyphenation{Archi-med-ean}

\def\D{{\Bbb D}}   % set of dyadic rational numbers

% --------------------------------------------------------------

% definitions for geometry

\def\P{\Bbb P}
\def\L{\Bbb L}
\def\Pl{\Bbb{PL}}
\def\B{\Bbb B}

\def\terminology{\medskip\goodbreak\f{\it Terminology.} }

% first used in geo0

\def\G{\Bbb G}
\def\IG{\Bbb I\Bbb G}
\def\IOG{\Bbb I\Bbb O\Bbb G}
\def\IOCG{\Bbb I\Bbb O\Bbb C\Bbb G}
\def\propapart{\mathrel{\kern1pt\parallel\kern-7pt\propto}}
\def\propfrom{\mathrel{\overline{\propto}}}
\def\propfromapart{\mathrel{\overline{\kern2pt\parallel\kern-7pt\propto}}}
\def\isosense{\mathrel{\uparrow\kern-3pt\uparrow}}
\def\isosensefrom{\mathrel{\overline{\isosense}}}
\def\fromsub{\mathrel{\kern -0.1em \in \kern -0.05em}} % modified for subscripts
\def\out{\mathop{\kern2pt\parallel\kern-8.8pt\in\kern1pt}\nolimits}
\def\0{\boldunslanted 0}
\def\linind{\text{ l.i.}}
\def\spans{\text{ spans}}

% first used in geo1

\def\igeom#1{(\P#1,\allowbreak\L#1,\allowbreak\Pl#1,\allowbreak\out#1)}

\def\cl{\text{ contra\-linear}}

\def\cp{\text{ contraplanar}}
\def\liesin{\subset}
\def\contains{\supset}
\def\liesout{\mathrel{\kern1.5pt\parallel\kern-7pt\liesin}}
\def\skew{\mathrel\text{skew}}

% first used in geo2

\def\iogeom#1{(\P#1,\allowbreak\L#1,\allowbreak\Pl#1,\allowbreak\out#1,
\allowbreak\B#1)}

\def\T{\Bbb S}

\def\tbigwedge{\textstyle\bigwedge}
\def\tbigvee{\textstyle\bigvee}

\def\meets{\mathrel{\times}}
\def\seg#1#2{\overline{#1#2}}
\def\polyline#1{\overline{#1}}
\def\raf{$\mapstochar\mkern -6mu\m@th \smash -\mkern -7mu\cleaders \hbox {$\mkern -2mu\smash -\mkern -2mu$}\hfill \mkern -7mu\mathord \rightarrow $}
\def\halfline#1#2{\vbox {\m@th \ialign {##\crcr \raf \crcr \noalign {\kern -\p@ \nointerlineskip } $\hfil\mathstrut\displaystyle {#1#2}\hfil $\crcr }}}
\def\int{\fn{int}} \def\ext{\fn{ext}}

\def\subsetll{\mathrel{\subset\kern-7pt\cdot}}
\def\HP{\Bbb{HP}}
\def\cell{{\Bbb C}}
\def\tricell#1#2#3{\blacktriangle #1#2#3}
\def\quadcell#1#2#3#4{\blacklozenge\kern1pt #1#2#3#4}
\def\poly{{\Bbb{PG}}}
\def\bpoly{{\Bbb{BPG}}}
\def\inhab{\fn{inhab}}
\def\uninhab{\fn{uninhab}}
\def\outhab{\fn{outhab}}
\def\disj{\fn{disj}}
\def\disc{\fn{disc}}
\def\finer{\mathrel{\ll}}
\def\coarser{\mathrel{\gg}}
\def\compl#1{\overline{#1}}
\def\dcompl#1{\overline{\overline{#1}}}
\def\bounded{\fn{bounded}}
\def\ordered{\fn{ordered}}
\def\wordered{\fn{ordered}_1}
\def\conlines{\fn{conlines}}

\def\CONC{\text{CONC}}

% first used in geo3

\def\preparallel{\mathrel{|}}

\def\congA{=_1}
\def\congB{=_2}

\def\vec#1#2{\overrightarrow{\mathstrut #1#2}}
\def\u{\bold u} \def\v{\bold v} \def\w{\bold w}
\def\x{\bold x} \def\y{\bold y} \def\z{\bold z}
\def\propA#1#2#3#4{{#1:#2}\,:\kern1pt{#3:#4}}
\def\propB#1#2#3#4{{#1:#2}\,:\!:\kern1pt{#3:#4}}
\def\1{\boldunslanted 1}
\def\prat#1{\langle #1 \rangle}
\def\medprat#1{\bigl\langle #1 \bigr\rangle}

\def\DVR{{\cal DVR}}

% first used in geo4

\def\iocgeom#1{(\P#1,\allowbreak\L#1,\allowbreak\Pl#1,\allowbreak\out#1,
\allowbreak\B#1,\allowbreak\shorter#1)}

\def\shorter{\prec}
\def\shortereq{\preceq}
\def\longer{\succ}
\def\longereq{\succeq}
\def\smaller{\prec}
\def\smallereq{\preceq}
\def\bigger{\succ}
\def\biggereq{\succeq}
\def\incong{\kern0.5pt\mathrel{\raise1pt\hbox{$\parallel$}\kern-9.8pt\cong}\kern-0.9pt}

\def\C#1#2{{\seg{#1}{#2} \cong \seg{#1'}{#2'}}}
\def\I#1#2{{\seg{#1}{#2} \incong \seg{#1'}{#2'}}}
\def\s#1#2{{\seg{#1}{#2} \shorter \seg{#1'}{#2'}}}
\def\l#1#2{{\seg{#1}{#2} \longer \seg{#1'}{#2'}}}

\def\acute{\text{ acute}}  \def\acutes{\text{ acute}} 
\def\obtuse{\text{ obtuse}}  
\def\isright{\text{ right}} \def\areright{\text{ right}}

\def\cfour#1#2#3#4#5#6#7#8{\overline{#1,#2,#3,#4}\cong\overline{#5,#6,#7,#8}}

\def\full{180^\circ}
\def\midp#1#2{\text{ is a midpoint of }#1\ \allowbreak\text{and}\ \allowbreak#2}
\def\subsupp{\text{ sub.supp.}}

\def\height{\fn{ht}}

\def\samearea{\approx}
\def\lessarea{\prec} \def\morearea{\succ}
\def\lesseqarea{\preceq} \def\moreeqarea{\succeq}

\def\samecontent{\mathrel{\approx\kern-2.1pt\approx}}
\def\lesscontent{\mathrel{\prec\kern-5pt\prec}}
\def\morecontent{\mathrel{\succ\kern-5pt\succ}}
\def\lesseqcontent{\mathrel{\preceq\kern-5pt\preceq}}
\def\moreeqcontent{\mathrel{\succeq\kern-5pt\succeq}}

\def\lbounded{\fn{circle-bounded}}

% first used in geo5

\def\sep{\fn{sep}}
\def\similar{\simeq}
\def\fip{\odot}

% first used in geo6

\hyphenation{Archi-me-dean}
\hyphenation{Dede-kind}

% first used in geo7

\hyphenation{homo-mor-ph-ism}
\hyphenation{mono-mor-ph-ism}
\hyphenation{iso-mor-ph-ism}

% first used in geo8

\def\constrB{\mapsto_{1,2}}
\def\constrC{\mapsto_{\text{1-3}}}
\def\constrD{\kern1.5pt\mathrel{\mapstochar\kern-1.5pt\mapsto}}
\def\constrE{\kern1.5pt\mathrel{\mapstochar\kern-1.5pt\mapsto_{1,2}}}
\def\constr{\constrE}
\def\constrF{\kern1.5pt\mathrel{\mapstochar\kern-1.5pt\mapsto_{\text{1-3}}}}
\def\constrH{\mapsto_p}
\def\constrJ{\mapsto_s}
\def\constrL{\kern1.5pt\mathrel{\mapstochar\kern-1.5pt\mapsto_c}}
\def\equivA{\mathrel{\leftarrow\kern-4.5pt\mapstochar\kern-3pt\rightarrow}}
\def\equivB{\equivA_{1,2}}
\def\equivC{\equivA_{\text{1-3}}}
\def\equivD{\mathrel{\leftarrow\kern-4.5pt\mapstochar\kern1.5pt\mapstochar\kern-3pt\rightarrow}}
\def\equivE{\equivD_{1,2}}
\def\equivF{\equivD_{\text{1-3}}}
\def\equivH{\equivA_p}
\def\equivJ{\equivA_s}
\def\equivL{\equivD_c}
\def\constrstar{\mapsto^\circ}

\def\PLP{\Bbb{PLP}}
\def\content{\mathrel{\kern-1pt\Supset\kern-1pt}}

\hyphenation{constructi-bi-lity}

\def\runninghead{}
\font\sfont=cmsy7
\newcount\startpage
\headline={\ifnum\pageno=\startpage\hfill\else{\def\S{{\sfont\char"78}}%
\smallit\runninghead}\hfill\firstmark\hfill\fi}

% for building the table of contents

\font\headfont=pncb at 12pt
\def\head#1{\startpage=\pageno\centerline{\headfont #1}}

\def\subhead#1{\par\vskip15pt plus30pt minus5pt\bigbreak\penalty-1000
\flushpar{\bf\font\boldsymbol=cmbsy10%
\def\S{{\boldsymbol\char"78}}#1}\nobreak\par\nobreak\vskip5pt plus1pt
minus2pt\nobreak\noindent\ignorespaces}

\def\subsubhead#1{\bigpagebreak\flushpar%
{\it #1}\smallskip\flushpar\ignorespaces}

%\long\def\skip\proof#1\qed{\proof[#1]\qed}
\long\def\skip\proof#1\qed{}

\def\head#1{\startpage=\pageno%
\write1{\bigbreak\noindent #1\dotfill\folio\par}%
\centerline{\headfont #1}}

\def\subhead#1{\par\vskip15pt plus30pt minus5pt\bigbreak\penalty-1000
\flushpar{\bf\font\boldsymbol=cmbsy10%
\write1{\noindent #1\dotfill\folio\par}%
\def\S{{\boldsymbol\char"78}}#1}\nobreak\par\nobreak\vskip5pt plus1pt
minus2pt\nobreak\noindent\ignorespaces}

\def\subsubhead#1{\bigpagebreak\flushpar%
\write1{#1\dotfill\folio\par}%
{\it #1}\smallskip\flushpar\ignorespaces}

\let\globalsisloaded=\relax

\ifx\globalsisloaded\relax\else
\let\globalsisloaded=\relax\fi

{ \def\head#1{\centerline{\headfont #1}}

\def\subhead#1{\par\vskip15pt plus30pt minus5pt\bigbreak\penalty-1000
\flushpar{\bf\font\boldsymbol=cmbsy10%
\def\S{{\boldsymbol\char"78}}#1}\nobreak\par\nobreak\vskip5pt plus1pt
minus2pt\nobreak\noindent\ignorespaces}

\head{Constructive Derivation of}
\head{Three-Dimensional Axiomatic Geometry}

\bigskip

\head{\i{Peter Fletcher}}

\head{\i{School of Computer Science and Mathematics}}

\head{\i{Keele University}}

\head{\i{Keele, Staffordshire, ST5 2BG, United Kingdom}}

\head{\i{2026}}

\bigskip

\subhead{Abstract}
This study is a rigorous reconstruction of three-dimensional axiomatic geometry,
from the standpoint of Bishop-style constructivism.

The ground covered is roughly that of Hilbert's \i{Foundations of Geometry}
[11], including analytic models of geometry, various topologies, Desargues' theorem,
vectors and proportion, construction of number systems from geometry,
coordinate systems, the theory of area of polygonal regions, Pascal's theorem,
inner products, Pythagoras' theorem, the Euclidean and Archimedean theories of
measurement, homomorphisms between geometries, completeness, and constructions
using ruler and compasses. My axioms are constructive versions of Hilbert's.

A special interest of this study is establishing the relationship between
geometric concepts in space and algebraic concepts for numbers. It turns out
that different types of geometry are equivalent to different types of number
system.

\newpage

\head{Contents}

}

\par \penalty -200\vskip \bigskipamount \noindent Motivation and Explanatory Remarks\cleaders \hbox {$\mathsurround \z@ \mkern 1.5mu.\mkern 1.5mu$}\hfill 6\par 
Is analysis just one-dimensional geometry?\cleaders \hbox {$\mathsurround \z@ \mkern 1.5mu.\mkern 1.5mu$}\hfill 6\par 
Constructive reasoning\cleaders \hbox {$\mathsurround \z@ \mkern 1.5mu.\mkern 1.5mu$}\hfill 7\par 
Natural deduction proofs\cleaders \hbox {$\mathsurround \z@ \mkern 1.5mu.\mkern 1.5mu$}\hfill 10\par 
Other work on constructive axiomatic geometry\cleaders \hbox {$\mathsurround \z@ \mkern 1.5mu.\mkern 1.5mu$}\hfill 11\par 
References\cleaders \hbox {$\mathsurround \z@ \mkern 1.5mu.\mkern 1.5mu$}\hfill 12\par 
\par \penalty -200\vskip \bigskipamount \noindent Chapter 0: Preliminaries\cleaders \hbox {$\mathsurround \z@ \mkern 1.5mu.\mkern 1.5mu$}\hfill 14\par 
\noindent 0.1. Logic\cleaders \hbox {$\mathsurround \z@ \mkern 1.5mu.\mkern 1.5mu$}\hfill 15\par 
\noindent 0.2. Classes, sets and sharp sets\cleaders \hbox {$\mathsurround \z@ \mkern 1.5mu.\mkern 1.5mu$}\hfill 16\par 
\noindent 0.3. The apartness topology\cleaders \hbox {$\mathsurround \z@ \mkern 1.5mu.\mkern 1.5mu$}\hfill 17\par 
\noindent 0.4. The `infinitely many' quantifier\cleaders \hbox {$\mathsurround \z@ \mkern 1.5mu.\mkern 1.5mu$}\hfill 18\par 
\noindent 0.5. Relations\cleaders \hbox {$\mathsurround \z@ \mkern 1.5mu.\mkern 1.5mu$}\hfill 19\par 
\noindent 0.6. Order\cleaders \hbox {$\mathsurround \z@ \mkern 1.5mu.\mkern 1.5mu$}\hfill 21\par 
\noindent 0.7. Functions\cleaders \hbox {$\mathsurround \z@ \mkern 1.5mu.\mkern 1.5mu$}\hfill 25\par 
\noindent 0.8. Order homomorphisms, monomorphisms and isomorphisms\cleaders \hbox {$\mathsurround \z@ \mkern 1.5mu.\mkern 1.5mu$}\hfill 26\par 
\noindent 0.9. Countable sets\cleaders \hbox {$\mathsurround \z@ \mkern 1.5mu.\mkern 1.5mu$}\hfill 27\par 
\noindent 0.10. Ordered abelian groups (oags)\cleaders \hbox {$\mathsurround \z@ \mkern 1.5mu.\mkern 1.5mu$}\hfill 27\par 
\noindent 0.11. Homomorphisms of ordered abelian groups\cleaders \hbox {$\mathsurround \z@ \mkern 1.5mu.\mkern 1.5mu$}\hfill 31\par 
\noindent 0.12. Archimedean ordered abelian groups with halves\cleaders \hbox {$\mathsurround \z@ \mkern 1.5mu.\mkern 1.5mu$}\hfill 34\par 
\noindent 0.13. Ordered division algebras\cleaders \hbox {$\mathsurround \z@ \mkern 1.5mu.\mkern 1.5mu$}\hfill 36\par 
\noindent 0.14. Square roots\cleaders \hbox {$\mathsurround \z@ \mkern 1.5mu.\mkern 1.5mu$}\hfill 40\par 
\noindent 0.15. Ordered fields\cleaders \hbox {$\mathsurround \z@ \mkern 1.5mu.\mkern 1.5mu$}\hfill 41\par 
\noindent 0.16. Homomorphisms of ordered division algebras (and fields)\cleaders \hbox {$\mathsurround \z@ \mkern 1.5mu.\mkern 1.5mu$}\hfill 41\par 
\noindent 0.17. Archimedean ordered division algebras (and fields)\cleaders \hbox {$\mathsurround \z@ \mkern 1.5mu.\mkern 1.5mu$}\hfill 44\par 
\noindent 0.18. Subfields\cleaders \hbox {$\mathsurround \z@ \mkern 1.5mu.\mkern 1.5mu$}\hfill 47\par 
\noindent 0.19. Real numbers\cleaders \hbox {$\mathsurround \z@ \mkern 1.5mu.\mkern 1.5mu$}\hfill 48\par 
\noindent 0.20. Completeness\cleaders \hbox {$\mathsurround \z@ \mkern 1.5mu.\mkern 1.5mu$}\hfill 50\par 
\noindent 0.21. Tuples\cleaders \hbox {$\mathsurround \z@ \mkern 1.5mu.\mkern 1.5mu$}\hfill 51\par 
\noindent 0.22. Triple models of geometry\cleaders \hbox {$\mathsurround \z@ \mkern 1.5mu.\mkern 1.5mu$}\hfill 71\par 
Points, lines and planes\cleaders \hbox {$\mathsurround \z@ \mkern 1.5mu.\mkern 1.5mu$}\hfill 71\par 
The incidence relations\cleaders \hbox {$\mathsurround \z@ \mkern 1.5mu.\mkern 1.5mu$}\hfill 73\par 
The betweenness relation\cleaders \hbox {$\mathsurround \z@ \mkern 1.5mu.\mkern 1.5mu$}\hfill 80\par 
The length order and congruence relations\cleaders \hbox {$\mathsurround \z@ \mkern 1.5mu.\mkern 1.5mu$}\hfill 83\par 
\noindent 0.23. Weak counterexamples\cleaders \hbox {$\mathsurround \z@ \mkern 1.5mu.\mkern 1.5mu$}\hfill 83\par 
\par \penalty -200\vskip \bigskipamount \noindent Chapter 1: Incidence Geometries\cleaders \hbox {$\mathsurround \z@ \mkern 1.5mu.\mkern 1.5mu$}\hfill 86\par 
\noindent 1.1. Incidence geometries\cleaders \hbox {$\mathsurround \z@ \mkern 1.5mu.\mkern 1.5mu$}\hfill 86\par 
\noindent 1.2. Basic incidence theorems\cleaders \hbox {$\mathsurround \z@ \mkern 1.5mu.\mkern 1.5mu$}\hfill 87\par 
\noindent 1.3. Collinearity and contralinearity\cleaders \hbox {$\mathsurround \z@ \mkern 1.5mu.\mkern 1.5mu$}\hfill 92\par 
\noindent 1.4. A line lying in or out of a plane\cleaders \hbox {$\mathsurround \z@ \mkern 1.5mu.\mkern 1.5mu$}\hfill 97\par 
\noindent 1.5. Coplanarity and contraplanarity\cleaders \hbox {$\mathsurround \z@ \mkern 1.5mu.\mkern 1.5mu$}\hfill 105\par 
\noindent 1.6. Meeting lines and planes, and skew lines\cleaders \hbox {$\mathsurround \z@ \mkern 1.5mu.\mkern 1.5mu$}\hfill 110\par 
\noindent 1.7. The closest-point hypotheses\cleaders \hbox {$\mathsurround \z@ \mkern 1.5mu.\mkern 1.5mu$}\hfill 119\par 
\noindent 1.8. Triple models\cleaders \hbox {$\mathsurround \z@ \mkern 1.5mu.\mkern 1.5mu$}\hfill 121\par 
\noindent 1.9. The independence of the incidence axioms\cleaders \hbox {$\mathsurround \z@ \mkern 1.5mu.\mkern 1.5mu$}\hfill 130\par 
\par \penalty -200\vskip \bigskipamount \noindent Chapter 2: Incidence-Order Geometries\cleaders \hbox {$\mathsurround \z@ \mkern 1.5mu.\mkern 1.5mu$}\hfill 133\par 
\noindent 2.1. Incidence-order geometries\cleaders \hbox {$\mathsurround \z@ \mkern 1.5mu.\mkern 1.5mu$}\hfill 133\par 
\noindent 2.2. Ordered tuples of points\cleaders \hbox {$\mathsurround \z@ \mkern 1.5mu.\mkern 1.5mu$}\hfill 145\par 
\noindent 2.3. Two-dimensional forms of Pasch's axiom\cleaders \hbox {$\mathsurround \z@ \mkern 1.5mu.\mkern 1.5mu$}\hfill 163\par 
\noindent 2.4. Dividing a line, plane or space into two `sides'\cleaders \hbox {$\mathsurround \z@ \mkern 1.5mu.\mkern 1.5mu$}\hfill 164\par 
\noindent 2.5. Parallel and meeting planes and lines\cleaders \hbox {$\mathsurround \z@ \mkern 1.5mu.\mkern 1.5mu$}\hfill 200\par 
\noindent 2.6. Line segments\cleaders \hbox {$\mathsurround \z@ \mkern 1.5mu.\mkern 1.5mu$}\hfill 221\par 
\noindent 2.7. Polylines\cleaders \hbox {$\mathsurround \z@ \mkern 1.5mu.\mkern 1.5mu$}\hfill 238\par 
\noindent 2.8. Halflines\cleaders \hbox {$\mathsurround \z@ \mkern 1.5mu.\mkern 1.5mu$}\hfill 268\par 
\noindent 2.9. Angles\cleaders \hbox {$\mathsurround \z@ \mkern 1.5mu.\mkern 1.5mu$}\hfill 276\par 
\noindent 2.10. Halfplanes, cells and polygons\cleaders \hbox {$\mathsurround \z@ \mkern 1.5mu.\mkern 1.5mu$}\hfill 285\par 
\noindent 2.11. The order topology\cleaders \hbox {$\mathsurround \z@ \mkern 1.5mu.\mkern 1.5mu$}\hfill 415\par 
\noindent 2.12. Triple models\cleaders \hbox {$\mathsurround \z@ \mkern 1.5mu.\mkern 1.5mu$}\hfill 418\par 
\par \penalty -200\vskip \bigskipamount \noindent Chapter 3: Euclidean Incidence-Order Geometries\cleaders \hbox {$\mathsurround \z@ \mkern 1.5mu.\mkern 1.5mu$}\hfill 428\par 
\noindent 3.1. The axioms of parallels\cleaders \hbox {$\mathsurround \z@ \mkern 1.5mu.\mkern 1.5mu$}\hfill 428\par 
\noindent 3.2. Consequences of the axioms of parallels\cleaders \hbox {$\mathsurround \z@ \mkern 1.5mu.\mkern 1.5mu$}\hfill 429\par 
\noindent 3.3. Desargues' theorem\cleaders \hbox {$\mathsurround \z@ \mkern 1.5mu.\mkern 1.5mu$}\hfill 459\par 
\noindent 3.4. Vectors and proportion\cleaders \hbox {$\mathsurround \z@ \mkern 1.5mu.\mkern 1.5mu$}\hfill 484\par 
\noindent 3.5. Vector ratios\cleaders \hbox {$\mathsurround \z@ \mkern 1.5mu.\mkern 1.5mu$}\hfill 564\par 
\noindent 3.6. Directed vector ratios\cleaders \hbox {$\mathsurround \z@ \mkern 1.5mu.\mkern 1.5mu$}\hfill 583\par 
\noindent 3.7. Coordinate functions on lines and planes\cleaders \hbox {$\mathsurround \z@ \mkern 1.5mu.\mkern 1.5mu$}\hfill 599\par 
\noindent 3.8. Coordinate frames, projections and coordinate functions\cleaders \hbox {$\mathsurround \z@ \mkern 1.5mu.\mkern 1.5mu$}\hfill 611\par 
\noindent 3.9. Triple models\cleaders \hbox {$\mathsurround \z@ \mkern 1.5mu.\mkern 1.5mu$}\hfill 636\par 
\par \penalty -200\vskip \bigskipamount \noindent Chapter 4: Incidence-Order-Congruence Geometries\cleaders \hbox {$\mathsurround \z@ \mkern 1.5mu.\mkern 1.5mu$}\hfill 652\par 
\noindent 4.1. Incidence-order-congruence geometries\cleaders \hbox {$\mathsurround \z@ \mkern 1.5mu.\mkern 1.5mu$}\hfill 652\par 
\noindent 4.2. Order and congruence of angles\cleaders \hbox {$\mathsurround \z@ \mkern 1.5mu.\mkern 1.5mu$}\hfill 684\par 
\noindent 4.3. Acute, obtuse and right angles\cleaders \hbox {$\mathsurround \z@ \mkern 1.5mu.\mkern 1.5mu$}\hfill 729\par 
\noindent 4.4. Midpoints, perpendiculars, mediators and orthogonal projections\cleaders \hbox {$\mathsurround \z@ \mkern 1.5mu.\mkern 1.5mu$}\hfill 735\par 
\noindent 4.5. Orthogonal and orthonormal coordinate frames\cleaders \hbox {$\mathsurround \z@ \mkern 1.5mu.\mkern 1.5mu$}\hfill 828\par 
\noindent 4.6. Reflection of a point in a plane\cleaders \hbox {$\mathsurround \z@ \mkern 1.5mu.\mkern 1.5mu$}\hfill 831\par 
\noindent 4.7. Transporting a point from one line to another\cleaders \hbox {$\mathsurround \z@ \mkern 1.5mu.\mkern 1.5mu$}\hfill 837\par 
\noindent 4.8. Transporting a point from one plane to another\cleaders \hbox {$\mathsurround \z@ \mkern 1.5mu.\mkern 1.5mu$}\hfill 844\par 
\noindent 4.9. Transporting a point in three-dimensional space\cleaders \hbox {$\mathsurround \z@ \mkern 1.5mu.\mkern 1.5mu$}\hfill 856\par 
\noindent 4.10. The sum of line segments\cleaders \hbox {$\mathsurround \z@ \mkern 1.5mu.\mkern 1.5mu$}\hfill 864\par 
\noindent 4.11. The sum of angles\cleaders \hbox {$\mathsurround \z@ \mkern 1.5mu.\mkern 1.5mu$}\hfill 871\par 
\noindent 4.12. Points lying on a circle\cleaders \hbox {$\mathsurround \z@ \mkern 1.5mu.\mkern 1.5mu$}\hfill 887\par 
\noindent 4.13. The ordered abelian group ${\fam \tw@ P}_{0,1}(l)$ on the points of a line\cleaders \hbox {$\mathsurround \z@ \mkern 1.5mu.\mkern 1.5mu$}\hfill 891\par 
\noindent 4.14. Cells and polygons\cleaders \hbox {$\mathsurround \z@ \mkern 1.5mu.\mkern 1.5mu$}\hfill 909\par 
\noindent 4.15. The congruence topology\cleaders \hbox {$\mathsurround \z@ \mkern 1.5mu.\mkern 1.5mu$}\hfill 964\par 
\noindent 4.16. Triple models\cleaders \hbox {$\mathsurround \z@ \mkern 1.5mu.\mkern 1.5mu$}\hfill 967\par 
\par \penalty -200\vskip \bigskipamount \noindent Chapter 5: Euclidean Incidence-Order-Congruence Geometries\cleaders \hbox {$\mathsurround \z@ \mkern 1.5mu.\mkern 1.5mu$}\hfill 983\par 
\noindent 5.1. The axioms of parallels\cleaders \hbox {$\mathsurround \z@ \mkern 1.5mu.\mkern 1.5mu$}\hfill 983\par 
\noindent 5.2. Consequences of the axioms of parallels\cleaders \hbox {$\mathsurround \z@ \mkern 1.5mu.\mkern 1.5mu$}\hfill 990\par 
\noindent 5.3. Points lying on a circle\cleaders \hbox {$\mathsurround \z@ \mkern 1.5mu.\mkern 1.5mu$}\hfill 1013\par 
\noindent 5.4. Orthogonal and orthonormal coordinate frames\cleaders \hbox {$\mathsurround \z@ \mkern 1.5mu.\mkern 1.5mu$}\hfill 1027\par 
\noindent 5.5. Relation between vectors and congruence\cleaders \hbox {$\mathsurround \z@ \mkern 1.5mu.\mkern 1.5mu$}\hfill 1030\par 
\noindent 5.6. Similarity of triangles and proportion\cleaders \hbox {$\mathsurround \z@ \mkern 1.5mu.\mkern 1.5mu$}\hfill 1045\par 
\noindent 5.7. Pascal's theorem\cleaders \hbox {$\mathsurround \z@ \mkern 1.5mu.\mkern 1.5mu$}\hfill 1049\par 
\noindent 5.8. The Euclidean length-measurement function\cleaders \hbox {$\mathsurround \z@ \mkern 1.5mu.\mkern 1.5mu$}\hfill 1062\par 
\noindent 5.9. Inner products and Pythagoras' theorem\cleaders \hbox {$\mathsurround \z@ \mkern 1.5mu.\mkern 1.5mu$}\hfill 1068\par 
\noindent 5.10. Cells and polygons\cleaders \hbox {$\mathsurround \z@ \mkern 1.5mu.\mkern 1.5mu$}\hfill 1088\par 
\noindent 5.11. Triple models\cleaders \hbox {$\mathsurround \z@ \mkern 1.5mu.\mkern 1.5mu$}\hfill 1128\par 
\par \penalty -200\vskip \bigskipamount \noindent Chapter 6: The Archimedean Axiom\cleaders \hbox {$\mathsurround \z@ \mkern 1.5mu.\mkern 1.5mu$}\hfill 1132\par 
\noindent 6.1. Archimedean axiom for Euclidean incidence-order geometries\cleaders \hbox {$\mathsurround \z@ \mkern 1.5mu.\mkern 1.5mu$}\hfill 1132\par 
\noindent 6.2. Archimedean axiom for incidence-order-congruence geometries\cleaders \hbox {$\mathsurround \z@ \mkern 1.5mu.\mkern 1.5mu$}\hfill 1136\par 
\noindent 6.3. Archimedean length measurement\cleaders \hbox {$\mathsurround \z@ \mkern 1.5mu.\mkern 1.5mu$}\hfill 1140\par 
\noindent 6.4. Relation between length-measurement and the oag ${\fam \tw@ P}_{0,1}(l)$\cleaders \hbox {$\mathsurround \z@ \mkern 1.5mu.\mkern 1.5mu$}\hfill 1145\par 
\noindent 6.5. Relation between Euclidean and Archimedean length-measurement\cleaders \hbox {$\mathsurround \z@ \mkern 1.5mu.\mkern 1.5mu$}\hfill 1148\par 
\par \penalty -200\vskip \bigskipamount \noindent Chapter 7: Homomorphisms and the Completeness Axiom\cleaders \hbox {$\mathsurround \z@ \mkern 1.5mu.\mkern 1.5mu$}\hfill 1157\par 
\noindent 7.1. Homomorphisms, monomorphisms, isomorphisms of geometries\cleaders \hbox {$\mathsurround \z@ \mkern 1.5mu.\mkern 1.5mu$}\hfill 1157\par 
\noindent 7.2. Properties preserved by homomorphisms and monomorphisms\cleaders \hbox {$\mathsurround \z@ \mkern 1.5mu.\mkern 1.5mu$}\hfill 1168\par 
\noindent 7.3. Subgeometries\cleaders \hbox {$\mathsurround \z@ \mkern 1.5mu.\mkern 1.5mu$}\hfill 1203\par 
\noindent 7.4. Monomorphisms and isomorphisms from a geometry to a triple model\cleaders \hbox {$\mathsurround \z@ \mkern 1.5mu.\mkern 1.5mu$}\hfill 1204\par 
\noindent 7.5. Induced monomorphisms between ordered fields and between geometries\cleaders \hbox {$\mathsurround \z@ \mkern 1.5mu.\mkern 1.5mu$}\hfill 1208\par 
\noindent 7.6. The completeness axiom\cleaders \hbox {$\mathsurround \z@ \mkern 1.5mu.\mkern 1.5mu$}\hfill 1225\par 
\par \penalty -200\vskip \bigskipamount \noindent Chapter 8: Ruler and Compasses Constructions\cleaders \hbox {$\mathsurround \z@ \mkern 1.5mu.\mkern 1.5mu$}\hfill 1234\par 
\noindent 8.1. Geometric constructions using intersection and transfer of line segments\cleaders \hbox {$\mathsurround \z@ \mkern 1.5mu.\mkern 1.5mu$}\hfill 1235\par 
\noindent 8.2. Extension of constructibility to lines and planes\cleaders \hbox {$\mathsurround \z@ \mkern 1.5mu.\mkern 1.5mu$}\hfill 1236\par 
\noindent 8.3. Constructibility for numbers\cleaders \hbox {$\mathsurround \z@ \mkern 1.5mu.\mkern 1.5mu$}\hfill 1273\par 
\noindent 8.4. Relation between geometric and numeric constructibility\cleaders \hbox {$\mathsurround \z@ \mkern 1.5mu.\mkern 1.5mu$}\hfill 1275\par 
\noindent 8.5. Extension of numeric constructibility to square roots\cleaders \hbox {$\mathsurround \z@ \mkern 1.5mu.\mkern 1.5mu$}\hfill 1285\par 
\noindent 8.6. Geometric constructions using compasses\cleaders \hbox {$\mathsurround \z@ \mkern 1.5mu.\mkern 1.5mu$}\hfill 1288\par 
\noindent 8.7. Relation between geometric constructibility using compasses and numeric constructibility using square roots\cleaders \hbox {$\mathsurround \z@ \mkern 1.5mu.\mkern 1.5mu$}\hfill 1299\par 
\noindent 8.8. Conclusion\cleaders \hbox {$\mathsurround \z@ \mkern 1.5mu.\mkern 1.5mu$}\hfill 1302\par

\openout1=contents.tex % This should be called only once for the document.

\newpage

\def\runninghead{Motivation and explanatory remarks}

\head{Motivation and Explanatory Remarks}

\subsubhead{Is analysis just one-dimensional geometry?}
We visualise the system of real numbers as the \ic{real line}, but are the real
numbers really the same as one-dimensional space? Analysis (the theory of the
real numbers) is defined in terms of order and algebraic functions; geometry
(the theory of space) is defined in terms of incidence, order (in a different
sense) and congruence. What is the relation between these concepts? I aim to
elucidate this.

Geometry can be built up in stages: first \i{incidence geometry}, based entirely
on the concept of a point lying on, or out of, a line or plane; then
\i{incidence-order} (or \i{affine}) \i{geometry}, based on incidence and the
concept of one point lying between two others on a line; then
\i{incidence-order-congruence} (or \i{metric}) \i{geometry}, based also on the
concept of one line segment being longer than another. A geometry is
\i{Euclidean}, \i{Archimedean} or \i{complete} iff it satisfies additional
axioms.

Analysis can also be built up in stages: first an \i{ordered set}, then an
\i{ordered abelian group} (with an order and an addition function), then an
\i{ordered division algebra} (with a multiplication function too), then an
\i{ordered field} (where multiplication is commutative). Ordered fields too can
be Archimedean and complete.

We find that the relation between these is as follows.

Given an ordered division algebra we can construct an analytic model of
three-dimensional geometry, in which the points are triples of elements of the
algebra (I shall call this a \i{triple model}). The triple model is a Euclidean
incidence-order geometry. If the algebra is a Pythagorean ordered field, the
triple model is an incidence-order-congruence geometry.

Conversely, given a Euclidean incidence-order geometry, we can construct a
\ic{number system}, an ordered division algebra of \i{directed vector ratios},
and an affine coordinate system can be set up, in which each point is
represented by a triple of directed vector ratios. If in addition we assume that
it is an incidence-order-\i{congruence} geometry then (via Pascal's theorem), we
obtain an ordered \i{field} of directed vector ratios (multiplication becomes
commutative).

On the other hand, given any incidence-order-congruence geometry, the points on
a line may regarded as an ordered abelian group. An orthonormal coordinate
system can be set up, in which each point is represented by a triple of points
on the axes.

In a Euclidean incidence-order-congruence geometry a length-measurement function
can be defined, in which the length of a line segment relative to another is
measured by a directed vector ratio.

In an Archimedean incidence-order-congruence geometry there is a quite different
way of defining a length-measurement function, in which the length of a line
segment relative to another is measured by a real number.

All these concepts are related by isomorphisms, given the appropriate axioms. In
a Euclidean and Archimedean incidence-order-congruence geometry the two
measurement theories agree (allowing for the fact that they use different number
systems).

Any Euclidean incidence-order geometry is isomorphic to the triple model
constructed from its directed vector ratios.

For any Euclidean and Archimedean incidence-order-congruence geometry, and any
choice of coordinate frame, there is a unique monomorphism from the geometry to
the triple model consistent with this coordinate frame. Moreover, the geometry
is complete iff the ordered field of directed vector ratios is complete.

The unique complete Archimedean ordered field is the real numbers. The unique
Euclidean, complete Archimedean incidence-order-congruence geometry is the
triple model constructed from the real numbers.

Thus constructive geometry is essentially equivalent to constructive analysis.

\subsubhead{Constructive reasoning}
There are several senses in which geometric reasoning could be said to be
\ic{constructive} [18]. My system is constructive in the sense of Bishop [4]. 
That
is to say, I use intuitionistic logic (i.e., logic without the principle of
excluded middle), but not the additional concepts of Brouwer's intuitionism (bar
induction, continuity principles, the creative subject) nor the special
principles of the Markov school of constructivism (Church's thesis, Markov's
principle). (See [5] or [6] for an introduction to these concepts.) The
philosophical basis of constructive logic and analysis is developed in full in
my book [7], where it is shown that any constructive proof may be regarded as a
specification of a construction operation: constructive logic is in fact a kind
of high-level programming language.

One of my motivations is to discover whether geometry can be derived in a purely
constructive way. Hilbert once wrote that \ic{Taking the principle of excluded
middle from the mathematician would be the same, say, as proscribing the
telescope to the astronomer or to the boxer the use of his fists} [12], so I
have taken his \i{Foundations of Geometry} (first edition) [11] as my text. I
find that it can all be derived without using the excluded middle, except that I
was unable to derive the theory of area in its full strength (see the assessment
at the end of \S5.10).

I include some Brouwerian weak counterexamples to show what is constructively
unprovable. See [8] for a full exposition of this technique and its history and
significance.

I shall make some general comments on constructive reasoning for the benefit of
those who are not used to it. The first surprise one encounters in constructive
mathematics is that equality is seen as a negative relation, defined in terms of
apartness. The primitive relation is $x \apart y$ ($x$ is apart from $y$), from
which we define equality, $x=y$, as $\NOT(x \apart y)$. We may then define
inequality, $x \ne y$, as $\NOT(x = y)$, which is weaker than $x \apart y$
(since in intuitionistic logic $\NOT\NOT A$ is weaker than $A$); but in fact we
rarely use inequality. Equality satisfies axioms such as transitivity,
$$ \forall x,y,z\ (x = y \and y = z \imp x = z), \eqno (1) $$
but a constructivist would derive this from the co-transitivity axiom of
apartness
$$ \forall x,y,z\ (x \apart z \imp x \apart y \OR y \apart z). \eqno (2) $$
The positive axiom (2) is seen as more fundamental than the negative axiom (1),
since (1) is merely the contrapositive of (2).

The same is true for many other relations. Thus the incidence relation, $a \in
l$ (meaning the point $a$ lies on the line $l$), is seen as negative. The basic
positive relation is $a \out l$ (meaning $a$ lies out of $l$), and $a \in l$ is
simply $\NOT(a \out l)$. Whereas incidence satisfies axioms such as
$$ \forall a,b\ \forall l\ (a = b \and b \in l \imp a \in l), \qquad
\forall a\ \forall l,m\ (a \in l \and l = m \imp a \in m) \eqno (3) $$
we regard these merely as corollaries of
$$ \forall a,b\ \forall l\ (a \out l \imp a \apart b \OR b \out l), \qquad
\forall a\ \forall l,m\ (a \out m \imp a \out l \OR l \apart m). \eqno (4) $$
In fact, (3) is simply the contrapositive of (4). The negation of incidence is
non-incidence: $a \notin l \iff \NOT(a \in l)$. (Generally, a relation symbol
with a diagonal slash through it ($\ne$, $\notin$) denotes a negated relation; a
relation symbol with two vertical lines through it ($\apart$, $\out$) denotes a
positive relation.)

The distinction between positive and negative relations is vital. Negative
relations such as $\in$ satisfy axioms like (3): I shall express this by saying
that the $\in$ relation \ic{respects equality}, i.e., it has the properties that
equality demands of it. Positive relations such as $\out$ satisfy axioms like
(4): I shall express this by saying that $\out$ \ic{respects apartness}, i.e.,
it has the properties that apartness demands of it. Many relations come in
positive-negative pairs like this, where in classical mathematics we would just
have the negative one; I shall call these \i{conjugate pairs} of relations. For
example, classically we have the (negative) concept of collinearity (points
$a,b,c$ are \i{collinear} iff $\exists l\ (a \in l \and b \in l \and c \in l)$);
constructively we understand this as the negation of the positive relation of
contralinearity ($a,b,c$ are \i{contralinear} iff $\forall l\ (a \out l \OR b
\out l \OR c \out l)$). Positive and negative relations behave quite differently
in proofs, and the distinction between them should be borne in mind continually.
Positive relations should not be given negative-sounding names (beginning with
\ic{non-}, \ic{un-} or \ic{in-}).

It pays to formulate the geometric axioms in positive form, i.e., in terms of
disjunctions of positive relations, as in (2) and (4), where classically one
would use conjunctions of negative relations, as in (1) and (3). The positive
form of the axiom is stronger than the corresponding negative form (which is
merely the contrapositive of the positive form). We shall find that, if we
formulate our axioms like this, any theorem that follows classically from the
negative form of the axioms will follow constructively from the positive form of
the axioms. This is the secret of the successful constructivisation of axiomatic
geometry. The positive form of the axioms will look strange and opaque at first,
but one comes to appreciate its beauty.

I must also comment on the special way the equality symbol \ic{$=$} is used in
constructive mathematics. Suppose, say, one is constructing the system of real
numbers. A classical mathematician might define a Cauchy sequence of rationals,
then define an equivalence relation $\simeq$ on Cauchy sequences, and then
define a real number as an equivalence class of Cauchy sequences under $\simeq$.
A constructive mathematician could do the same (Brouwer did), but the common
practice in constructive mathematics these days, following Bishop [4], is to
dispense with equivalence classes and just define a real number as a Cauchy
sequence. The price we pay for this simplification is that we must say \ic{$x
\simeq y$} everywhere where a classical mathematician would say \ic{$x = y$}.
This becomes tiresome. So we decide to use the \ic{$=$} symbol in future to
denote the equivalence relation $\simeq$. If we ever want to refer to equality
in the usual classical sense, i.e., $x = y$ in the sense of \ic{$x$ is $y$} or
\dic{\,\ic{$x$} and \ic{$y$} denote the same thing} then we shall write it as
\ic{$x \equiv y$}; this is useful mostly in definitions. We do something similar
whenever we define a new set: we stipulate what constitutes a member of the set
and we provide an equivalence relation $x=y$ for use with this set (and usually
an apartness relation $x \apart y$ too).

This funny way of using the \ic{$=$} symbol is not a philosophical difference
between constructive and classical mathematics but is simply a notational
convenience.

\subsubhead{Natural deduction proofs}
In order to establish whether the excluded middle is really dispensable I must
provide proofs at a high level of explicitness and rigour; yet I also want them
to be readable. So I have adopted a natural deduction style of proof. This works
by introducing and discharging variables and hypotheses. Here is an example.

\smallskip

\indentedlayout{ \linenostrue \linecount=0

\ind Consider any real $x$.

\iind Then $x^2-4x+4 = (x-2)^2 \ge 0$,

\iind so $x^2+4 \ge 4x$.

\ind This shows that $\forall x\ x^2+4 \ge 4x$.

}

\smallskip\f
Line 1 introduces a variable $x$ with arbitrary value. Lines 2--3 are indented
to show that they are dependent on this variable. Line 4 discharges the
variable: it is now a bound variable, universally quantified in the formula,
where before it was free.

Here is an example of introducing and discharging a hypothesis.

\smallskip

\indentedlayout{ \linenostrue \linecount=0

\ind Suppose $x \apart y$.

\iind Then $0 \apart y-x$,

\iind so $(y-x)(y-x)\inv = 1$,

\iind so $y(y-x)\inv = x(y-x)\inv + 1$.

\ind This shows that $x \apart y \imp y(y-x)\inv = x(y-x)\inv + 1$.

}

\smallskip\f
Line 1 introduces a hypothesis (involving previously introduced variables
$x,y$). Lines 2--4 are indented to show that they are dependent on the
hypothesis. Line 5 discharges the hypothesis: it is no longer dependent on the
hypothesis because the hypothesis is now incorporated in the formula.

We can also introduce a variable and a hypothesis simultaneously.

\smallskip

\indentedlayout{ \linenostrue \linecount=0

\ind Consider any real $x$ such that $x > 0$.

\iind Then \dots

\iind so $x\ln x + \frac1e \ge 0$.

\ind This shows that $\forall x\ \bigl(x > 0 \imp x\ln x + \frac1e \ge
0\bigr)$.

}

\smallskip\f
The lines between an introduction and a discharge are called a \i{block}. Blocks
may be nested, to allow variables and hypotheses to be introduced within others.
A variable is only defined within the scope of its block, i.e., between its
introduction and its discharge. Any statement is only valid within the scope of
its block, i.e., until some variable or hypothesis on which it depends is
discharged.

If you pay close attention to the block structure it will help immensely in
following the logic of the proof.

\medskip

A final word of advice. \i{Diagrams} are immensely important in geometry. They
are essential to understanding the proofs. That is why I have not provided any.
You do not get the benefit unless you draw your own.

\subsubhead{Other work on constructive axiomatic geometry}
Constructive axiom systems for projective geometry have been studied by Heyting
[9] (in three dimensions) and Mandelkern [17] (in two dimensions).

Heyting [10] developed the first axiom system for incidence geometry in the
plane, which could be extended to plane projective geometry. Similarly von Plato
[19] gave an axiom system for plane incidence geometry, which could be extended
to either projective geometry, Euclidean incidence geometry, or Euclidean
incidence geometry with a concept of orthogonality. Von Plato's incidence axioms
were revised to make them more positive by Li \etal\ [13].

A later system of von Plato's [20] is equivalent to Euclidean incidence-order
geometry in the plane, with order represented by giving the plane and every line
an orientation, so that one can say \ic{a point lies to the left of a line} and
\ic{a line crosses another line from left to right}. The axioms are simplified
slightly by Li [14]. Somewhat similarly, Kellison [15] defines incidence and
order in terms of two basic concepts: \ic{a point lies to the left of a line}
and \ic{one line segment is longer than another}.

Lombard \& Vesley [16] construct an axiom system for plane
incidence-order-con\-gruence geometry, based on Tarski's axioms. A single
six-place predicate, $Dist(a,b,c,d,e,f)$, meaning that the length of the line
segment $\seg ab$ plus the length of the line segment $\seg cd$ is greater than
the length of the line segment $\seg ef$, incorporates apartness, incidence,
order and congruence all at once.

Note that Beeson's constructive geometry [1,2] assumes Markov's principle,
which has the effect of erasing the distinction between positive and negative
relations; this takes him halfway towards classical logic. In [3] he adapts the
theory to remove the reliance on Markov's principle. A highly unusual feature
of Beeson's logic is that he rejects the co-transitivity principles $a < b \imp
a < c \OR c < b$ and $a \apart b \imp a \apart c \OR c \apart b$ [2, \p11; 3,
\p498]. The standpoint taken here seems to be akin to classical constructivity,
with all Skolem functions required to be continuous; this is very different
from the continuum as understood by Bishop and other constructivists.

These systems have a tendency to mix together logical axioms with geometric
axioms, or different types of geometric concept. In particular, in systems based
on Tarski's approach to geometry, even the simplest incidence concepts such as
collinearity and contralinearity must be defined in a complicated and
counterintuitive way in terms of betweenness and congruence [3]. In my work I am
concerned to separate the contributions of the logical concepts (equality and
apartness), incidence, order and congruence, and also to isolate the special
roles of the Euclidean, Archimedean and completeness axioms.

\subsubhead{References}

\ref
[1] Beeson, M. (2015) A constructive version of Tarski's geometry. \i{Annals of
Pure and Applied Logic}, {\bf 166}, 1199--1273. %DOI:10.1016/j.apal.2015.07.006

\ref
[2] Beeson, M. (2016) Constructive geometry and the parallel postulate.
\i{Bulletin of Symbolic Logic}, {\bf 22}, no.~1, 1--104. %DOI10.1017/bsl.2015.41

\ref
[3] Beeson, M. (2018) Brouwer and Euclid. \i{Indagationes Mathematicae}, {\bf
29}, 483--533.

\ref
[4] Bishop, E. (1967) \i{Foundations of Constructive Analysis.} New York:
McGraw-Hill.

\ref
[5] Bridges, D.S. \& Richman, F. (1987) \i{Varieties of constructive
mathematics.} Cambridge: Cambridge University Press.

\ref
[6] Dummett, M. (1977) \i{Elements of intuitionism.} Oxford: Oxford University
Press.

\ref
[7] Fletcher, P. (1998) \i{Truth, Proof and Infinity: A Theory of Constructions
and Constructive Reasoning}. Synthese Library (Studies in Epistemology, Logic,
Methodology and Philosophy of Science), vol.~276. Dordrecht: Kluwer Academic
Publishers.

\ref
[8] Fletcher, P. (2020) Brouwer's weak counterexamples and the creative subject:
a critical survey. \i{Journal of Philosophical Logic}, {\bf 49}, no.~6,
1111--1157.

\ref
[9] Heyting, A. (1928) Zur intuitionistischen Axiomatik der projektiven
Geometrie. \i{Mathematische Annalen}, {\bf 98}, 491--538.

\ref
[10] Heyting, A. (1959) Axioms for intuitionistic plane affine geometry.
\i{Studies in Logic and the Foundations of Mathematics}, 160--173.

\ref
[11] Hilbert, D. (1899) \i{The Foundations of Geometry,} first edition.
Translated by Townsend, E.J., 1950. Open Court Publishing Company, La Salle,
Illinois.

\ref
[12] Hilbert, D. (1927) The foundations of mathematics. Translation in van
Heijenoort, J. (1967) \i{From Frege to G\"odel: A Source Book in Mathematical
Logic, 1879--1931,} \pp 464-479. Cambridge, Massachusetts: Harvard University
Press.

\ref
[13] Li, D.F., Jia, P.F. \& Li, X.X. (2000) Simplifying von Plato's
axiomatization of constructive apartness geometry. \i{Annals of Pure and Applied
Logic,} {\bf 102}, no.~2, 1--26. %DOI:10.1016/S0168-0072(99)00031-7

\ref
[14] Li, D.F. (2023) Simplifying the axiomatization for ordered affine geometry
via a theorem prover. \i{Journal of Geometry}, {\bf 114}, no.~9,
%arXiv:2301.11206v2. %DOI:10.1007/s00022-023-00671-9

\ref
[15] Kellison, A. (2022) A machine-checked direct proof of the Steiner-Lehmus
theorem. \i{11th ACM SIGPLAN International Conference on Certified Programs and
Proofs (CPP) 2022}, 265--273.

\ref
[16] Lombard, M. \& Vesley, R. (1998) A common axiom set for classical and
intuitionistic plane geometry. \i{Annals of Pure and Applied Logic,} {\bf 95},
229--255.

\ref
[17] Mandelkern, M. (2016) A constructive real projective plane. \i{Journal of
Geometry}, {\bf 107}, 19--60.

\ref
[18] Vesley, R. (1999) Constructivity in geometry. \i{History and Philosophy of
Logic}, {\bf 20}, no.~3--4, 291--294. %DOI10.1080/01445349950044206

\ref
[19] von Plato, J. (1995) The axioms of constructive geometry. \i{Annals of Pure
and Applied Logic}, {\bf 76}, 169--200.

\ref
[20] von Plato, J. (1998) A constructive theory of ordered affine geometry.
\i{Indagationes Mathemematicae}, N.S., {\bf 9}, no. 4, 549--562.

\newpage

\ifx\globalsisloaded\relax\else
\let\globalsisloaded=\relax\fi

\def\runninghead{\S0: Preliminaries}

\head{Chapter 0: Preliminaries}

\bigbreak\f
\S0.1. Logic

\f
\S0.2. Classes, sets and sharp sets

\f
\S0.3. The apartness topology

\f
\S0.4. The \ic{infinitely many} quantifier

\f
\S0.5. Relations

\f
\S0.6. Order

\f
\S0.7. Functions

\f
\S0.8. Order homomorphisms, monomorphisms and isomorphisms

\f
\S0.9. Countable sets

\f
\S0.10. Ordered abelian groups (oags)

\f
\S0.11. Homomorphisms of ordered abelian groups

\f
\S0.12. Archimedean ordered abelian groups with halves

\f
\S0.13. Ordered division algebras

\f
\S0.14. Square roots

\f
\S0.15. Ordered fields

\f
\S0.16. Homomorphisms of ordered division algebras (and fields)

\f
\S0.17. Archimedean ordered division algebras (and fields)

\f
\S0.18. Subfields

\f
\S0.19. Real numbers

\f
\S0.20. Completeness

\f
\S0.21. Tuples

\f
\S0.22. Triple models of geometry

\f
\S0.23. Weak counterexamples

\bigbreak\f
This chapter develops the necessary mathematical apparatus underlying
constructive synthetic and analytic geometry. Because I am in a hurry to get
onto geometry I shall skip or sketch proofs when they involve standard algebraic
manipulation, or arguments familiar from classical mathematics, or are simply
dull. I shall give the more interesting or unfamiliar proofs in full. There is
little that is original in this chapter, at least before \S0.21; I am simply
reformulating concepts from constructive analysis for my purposes and applying
them to the construction of analytic models of geometry.

\subhead{0.1. Logic}
The syntactic precedence of the logical constants is as follows. $\forall$,
$\exists$ and $\NOT$ have highest precedence, followed by $\and$ and $\OR$,
followed by $\imp$ and $\iff$.

A finite conjunction may be written as $A_1 \wedge \cdots \wedge\, A_n$ or
$\bigwedge_{i=1}^n A_i$ or $\forall i:\set{1,\ldots n}\ A_i$.

A finite disjunction may be written as $A_1 \vee \cdots \vee A_n$ or
$\bigvee_{i=1}^n A_i$ or $\exists i:\set{1,\ldots n}\ A_i$.

\theorem 0.1. For any propositions $A,B$, the inference
$$ \frac{A \imp \NOT B \qquad \NOT A \imp \NOT B}{\NOT B} $$
is constructively valid.

\indentedlayout{

\proof

Suppose $A \imp \NOT B$ and $\NOT A \imp \NOT B$.

\ind Suppose $B$.

\iind Suppose $A$.

\iiind By the premise $A \imp \NOT B$, we have $\NOT B$,

\iiind which contradicts the hypothesis $B$.

\iind This contradiction shows that $\NOT A$.

\iind So by the premise $\NOT A \imp \NOT B$ we have $\NOT B$,

\iind which contradicts the hypothesis $B$.

\ind This contradiction shows that $\NOT B$.

This shows that if $A \imp \NOT B$ and $\NOT A \imp \NOT B$ then $\NOT B$. \qed
}

\medskip\f
This theorem shows that negative propositions (i.e., those of the form $\NOT B$
for some $B$) can be proved by cases, just as in classical logic. Note that
negative propositions include all equations, as well as statements of
incidence and congruence, so this is a very useful result.

\subhead{0.2. Classes, sets and sharp sets}

\defn A \i{class} is given by a criterion of membership. We write $x : A$
iff $x$ is a member of the class $A$. (I avoid the usual notation $x \in A$
because I want to use the \ic{$\in$} symbol for the geometric incidence relation
instead.)

\medskip\f
We use bounded quantifiers, $\forall x: A$ and $\exists x: A$, which range over
a class $A$.

\defn A \i{set} is a pair $(A,=)$, where $A$ is a class and $=$ is a binary
relation on it (called \i{equality}), such that

\blob $\forall x: A\ x = x$

\blob $\forall x,y: A\ (x = y \imp y = x)$

\blob $\forall x,y,z: A\ (x = y \and y = z \imp x = z)$.

\medskip\f
The negation of $=$ is $\ne$. I shall use the symbol \ic{$\equiv$} for
intensional equality: $x \equiv y$ holds iff $x$ and $y$ are the same
construction, not merely equal constructions with respect to the equality
relation, $=$, supplied as part of the definition of the set. It will be used
chiefly when saying \ic{Choose $x \equiv \cdots$} or \ic{Define $x \equiv
\cdots$} .

\defn A \i{sharp set} is a triple $(A,=,\apart)$, where $A$ is a class
and $=,\apart$ are binary relations on it, such that

\blob $\forall x: A\ x = x$

\blob $\forall x,y: A\ (x \apart y \imp y \apart x)$

\blob $\forall x,y,z: A\ (x \apart z \imp x \apart y \OR y \apart z)$

\blob $\forall x,y: A\ (x = y \iff \NOT\, x \apart y)$.

\medskip\f
If $(A,=,\apart)$ is a sharp set then $(A,=)$ is a set. In any sharp set
$(A,=,\apart)$,

\blob $\forall x,y,z: A\ (x = y \and y \apart z \imp x \apart z)$

\blob $\forall x,y,z: A\ (x \apart y \and y = z \imp x \apart z)$.

\medskip\f
I often write $x:(A,=)$ or $x:(A,=,\apart)$, meaning $x:A$. If $x \apart y$ I
say $x$ and $y$ are \i{apart} or \i{separate}. Thus, if, for example, I say
\ic{For any separate $x,y,z$, \dots}, I mean, for any $x,y,z$ such that $x
\apart y$ and $x \apart z$ and $y \apart z$.

\defn Equality of classes, sets or sharp sets is defined by
$$ A = B \iff \forall x: A\ x : B \and \forall x: B\ x : A. $$

\defn The subclass or subset relation is defined by
$$ A \subseteq B \iff \forall x: A\ x: B. $$

\defn A class, set or sharp set $A$ is \i{inhabited} iff $\exists x\ x : A$.

\defn Two classes, sets or sharp sets $A$ and $B$ are \i{disjoint} iff
$\NOT\exists x\ (x:A \and x:B)$.

\defn Given a class, set or sharp set $A$ and a condition $P$ applicable to
members of $A$, the \i{subclass} (or \i{subset}) $\comp{x: A}{P(x)}$ is the
class (or set or sharp set) whose members are all members of $A$ satisfying $P$
and whose $=$ and $\apart$ relations (if appropriate) are those of $A$
restricted to the subclass or subset.

\medskip\f
We introduce the following quantifier notation. (The variables range over an
arbitrary set or sharp set as appropriate.)

\smallskip

$\exists^{\le1}x\ A(x)$ is short for $\forall x,y\ (A(x) \and A(y) \imp x=y)$

$\exists!x\ A(x)$ is short for $\exists x\ \forall y\ (x=y \iff A(y))$, or
equivalently $\exists x\ A(x) \and \exists^{\le1}x\ A(x)$

$\exists!x_1,\ldots x_n\ A(x_1,\ldots x_n)$ is short for $\exists x_1,\ldots
x_n\ \forall y_1,\ldots y_n\ (x_1=y_1 \and \cdots \and x_n=y_n \iff A(y_1,\ldots
y_n))$

$\apart\!(x_1,\ldots x_n)$ is short for $x_1 \apart x_2 \and \cdots \and x_1
\apart x_n \and \cdots \and {x_{n-1} \apart x_n}$

$\ne\!(x_1,\ldots x_n)$ is short for $x_1 \ne x_2 \and \cdots \and x_1 \ne x_n
\and \cdots \and {x_{n-1} \ne x_n}$

$\forall^\# x_1,\ldots x_n\ A$ is short for $\forall x_1,\ldots x_n\
(\apart\!(x_1,\ldots x_n) \imp A)$

$\exists^\# x_1,\ldots x_n\ A$ is short for $\exists x_1,\ldots x_n\
(\apart\!(x_1,\ldots x_n) \and A)$

$\forall^{\ne} x_1,\ldots x_n\ A$ is short for $\forall x_1,\ldots x_n\
(\ne\!(x_1,\ldots x_n) \imp A)$

$\exists^{\ne} x_1,\ldots x_n\ A$ is short for $\exists x_1,\ldots x_n\
(\ne\!(x_1,\ldots x_n) \and A)$

\medskip\f
(Note that \ic{$\exists!$} means uniqueness up to equality, not up to $\equiv$.)

\subhead{0.3. The apartness topology}

\defn Define a topology on any sharp set $(A,=,\apart)$ as follows. A subset
$U \subseteq A$ is \i{open} iff
$$ \forall a: U\ \forall b: A\ (a \apart b \OR b : U). $$

\medskip\f
Example: in the real numbers, $(\R,=,\apart)$, the interval $(a,b)$ is open and
$[a,b]$ is not.

\theorem 0.2. This defines a topology.

\indentedlayout{

\skip\proof

It is immediate that $\emptyset$ and $A$ are open.

Consider any set $\cal C$ of open sets.

\ind Consider any $a:\bigcup\Cal C$.

\iind Choose a set $U:\Cal C$ such that $a: U$.

\iind For any $b: A$, we have $a \apart b \OR b : U$, so $a \apart b \OR
b : \bigcup\Cal C$.

\iind Thus $\forall b: A\ (a \apart b \OR b : \bigcup\Cal C)$.

\ind This shows that $\forall a:\bigcup\Cal C\ \forall b: A\ (a \apart b
\OR b : \bigcup\Cal C)$,

\ind i.e., $\bigcup\Cal C$ is open.

This shows that the union of any set of open sets is open.

Consider any open sets $U,V$.

\ind Consider any $a: U\cap V$ and any $b : A$.

\iind Then $a : U,V$,

\iind so $a \apart b \OR b : U$ and $a \apart b \OR b : V$,

\iind so $a \apart b \OR b : U \cap V$.

\ind This shows that $\forall a: U\cap V\ \forall b: A\ (a \apart b \OR
b : U \cap V)$,

\ind i.e., $U\cap V$ is open.

This shows that the intersection of two open sets is open.

Thus this is a topology. \qed }

\subhead{0.4. The \ic{infinitely many} quantifier}
The variables in this section range over an arbitrary sharp set. The notation
$a_1,\ldots a_m \apart b_1,\ldots b_n$ means that each of $a_1,\ldots a_m$ is
apart from each of $b_1,\ldots b_n$. The notation \ic{$a_1,\ldots,
\widehat{a_i},\ldots a_n$} means $a_1,\ldots a_n$ with $a_i$ omitted.

\theorem 0.3. For any $n \ge 1$,
$\forall^\# a_1,\ldots a_n\ \forall b\ \exists i:\{1,\ldots n\}\ b \apart
a_1,\ldots, \widehat{a_i},\ldots a_n$.

\indentedlayout{

\proof By induction on $n$. \qed }

\theorem 0.4. For any $n\ge 1$,
$\forall^\# a_1,\ldots a_{n+1}\ \forall b_1,\ldots b_n\ \exists i:\{1,\ldots
n+1\}\ a_i \apart b_1,\ldots b_n$.

\indentedlayout{

\proof By induction on $n$. \qed }

\theorem 0.5. For any $m,n\ge 1$,
$$ \forall^\# a_1,\ldots a_{m+n}\ \forall b_1,\ldots b_n\ \exists^{\ne}
i_1,\ldots
i_m:\{1,\ldots m+n\}\ a_{i_1},\ldots a_{i_m} \apart b_1,\ldots b_n. $$

\indentedlayout{

\proof By induction on $m$. \qed }

\defn We define the \ic{infinitely many} quantifier:

\smallskip

$\exists^\infty a\ A(a)$ is short for $\forall n\ge 1\ \exists^\# a_1,\ldots
a_n\ (A(a_1) \and \cdots \and A(a_n))$

\smallskip\f
where $A$ is any predicate.

\theorem 0.6. If $\exists^\infty a\ A(a)$ then, for any $m,n\ge 1$,
$$ \forall b_1,\ldots b_n\ \exists^\# c_1,\ldots c_m\ (A(c_1) \and \cdots \and
A(c_m) \and c_1,\ldots c_m \apart b_1,\ldots b_n). $$

\indentedlayout{

\proof

Consider any $m,n\ge 1$.

\ind Choose separate $a_1,\ldots a_{m+n}$ such that $A(a_1)\and\cdots\and
A(a_{m+n})$.

\ind Consider any $b_1,\ldots b_n$.

\iind By theorem~0.5 choose unequal $i_1,\ldots i_m:\{1,\ldots m+n\}$ such that
$a_{i_1},\ldots a_{i_m} \apart b_1,\ldots b_n$.

\iind Choose $c_1,\ldots c_m$ as $a_{i_1},\ldots a_{i_m}$ respectively.

\iind Then $\exists^\# c_1,\ldots c_m\ (A(c_1)\and\cdots\and A(c_m) \and
c_1,\ldots c_m \apart b_1,\ldots b_n)$.

\ind This shows that $\forall b_1,\ldots b_n\ \exists^\# c_1,\ldots c_m\
(A(c_1) \and \cdots \and A(c_m) \and c_1,\ldots c_m \apart b_1,\ldots b_n)$.

This proves the theorem. \qed }

\subhead{0.5. Relations}
A relation may occur between any number of classes, sets or sharp sets.

\def\r{\!\mathrel{R}\!} \def\r{\kern-0.5pt\mathrel{R}\kern-0.5pt}

We use the following extremely useful notation, for any binary relation $\r$
(written in infix notation).

$x_1,\ldots, x_m \r y$ \, is short for \, $x_1 \r y \and \cdots \and x_m \r y$

$x_1,\ldots, x_m \r y_1,\ldots, y_n$ \, is short for \, $x_1,\ldots, x_m \r y_1
\and \cdots \and x_1,\ldots, x_m \r y_n$

$x_1;\ldots; x_m \r y$ \, is short for \, $x_1 \r y \OR \cdots \OR x_m \r y$

$x_1;\ldots; x_m \r y_1;\ldots; y_n$ \, is short for \, $x_1;\ldots; x_m \r y_1
\OR \cdots \OR x_1;\ldots; x_m \r y_n$.

\medskip\f
If $m=0$ or $n=0$ then $x_1,\ldots, x_m \r y_1,\ldots, y_n$ is vacuously true
and $x_1;\ldots; x_m \r y_1;\ldots; y_n$ is vacuously false.

\medskip\f
The comma notation can be used in restricted quantifiers: for any formula $A$,

$\exists x_1,\ldots x_m \r y_1,\ldots y_n\ A$ \, is short for \, $\exists
x_1,\ldots x_m\ (x_1,\ldots x_m \r y_1,\ldots y_n \and A)$

$\forall x_1,\ldots x_m \r y_1,\ldots y_n\ A$ \, is short for \, $\forall
x_1,\ldots x_m\ (x_1,\ldots x_m \r y_1,\ldots y_n \imp A)$

\medskip\f
Other kinds of restricted quantifier are

$\exists^{\le1}x \r y\ A(x)$ \, is short for \, $\forall x_1,x_2 \r y\ (A(x_1)
\and A(x_2) \imp x_1=x_2)$

$\exists!x \r y\ A(x)$ \, is short for \, $\exists x_1 \r y\ \forall x_2 \r y\
(x_1=x_2 \iff A(x_2))$,

or equivalently \, $\exists x \r y\ A(x) \and \exists^{\le1}x \r y\ A(x)$;

$\exists^\# x_1,\ldots x_m \r y_1,\ldots y_n\ A$ \, is short for \, $\exists^\#
x_1,\ldots x_m\ (x_1,\ldots x_m \r y_1,\ldots y_n \and A)$

$\forall^\# x_1,\ldots x_m \r y_1,\ldots y_n\ A$ \, is short for \, $\forall^\#
x_1,\ldots x_m\ (x_1,\ldots x_m \r y_1,\ldots y_n \imp A)$.

\defn An $n$-ary relation $R$ on sets or sharp sets \i{respects equality in
its $i$th argument} iff
$$ \forall x_1,\ldots x_n\ \forall y\ (R(x_1,\ldots x_n) \and x_i = y \imp
R(x_1,\ldots x_{i-1}, y, x_{i+1}, \ldots x_n)). $$
$R$ \i{respects equality} iff it respects equality in each of its $n$ arguments.

\defn An $n$-ary relation $R$ on sharp sets \i{respects apartness in its
$i$th argument} iff
$$ \forall x_1,\ldots x_n\ \forall y\ (R(x_1,\ldots x_n) \imp x_i \apart y \OR
R(x_1,\ldots x_{i-1}, y, x_{i+1}, \ldots x_n)). $$
$R$ \i{respects apartness} iff it respects apartness in each of its $n$
arguments.

\medbreak\f
Note that if $R$ respects apartness in any argument then it respects equality in
the same argument. Any relation defined entirely in terms of relations that
respect equality respects equality: this will apply to all the relations we
consider, so we shall take it for granted every time. Respecting apartness,
however, will always need to be proved. These two concepts are sometimes called
\i{extensionality}.

The primitive relations usually come in opposite pairs, one of which is thought
of as \ic{positive} and respects apartness, while the other is thought of as
\ic{negative} and merely respects equality. I shall call these a \i{conjugate
pair}.

\defn Two binary relations, $\sim$ and $\simapart$, between sharp sets
$(A,=,\apart)$ and $(B,=,\apart)$, are a \i{conjugate pair} iff

\blob $\forall u: A\ \forall x: B\ (\NOT\, u \simapart x \iff u
\sim x)$

\blob $\forall u,v: A\ \forall x: B\ (u \simapart x \imp u \apart v
\OR v \simapart x)$ \quad ($\simapart$ respects apartness)

\blob $\forall u: A\ \forall x,y: B\ (u \simapart y \imp u
\simapart x \OR x \apart y)$ \quad ($\simapart$ respects apartness).

\medskip\f
The following are immediate consequences of these axioms.

\blob $\forall u,v: A\ \forall x: B\ (u \sim x \and v \simapart x
\imp u \apart v)$

\blob $\forall u: A\ \forall x,y: B\ (u \sim x \and u \simapart y \imp
x \apart y)$

\blob $\forall u,v: A\ \forall x: B\ (u = v \and v \simapart x \imp
u \simapart x)$ \quad ($\simapart$ respects equality)

\blob $\forall u: A\ \forall x,y: B\ (u \simapart x \and x = y \imp
u \simapart y)$ \quad ($\simapart$ respects equality)

\blob $\forall u,v: A\ \forall x: B\ (u = v \and v \sim x \imp
u \sim x)$ \quad ($\sim$ respects equality)

\blob $\forall u: A\ \forall x,y: B\ (u \sim x \and x=y \imp u \sim y)$
\quad ($\sim$ respects equality)

\defn A binary relation between a class $A$ and the same class is said to be
\i{on} $A$. Similarly for sets and sharp sets.

\defn A binary relation $\simapart$ on a sharp set $(A,=,\apart)$ is a
\i{distinction relation} iff

\blob $\forall x,y: A\ (x \simapart y \imp x \apart y)$ \ (we say
$\simapart$ is \i{co-reflexive})

\blob $\forall x,y: A\ (x \simapart y \imp y \simapart x)$ \ (we say
$\simapart$ is \i{symmetric})

\blob $\forall x,y,z: A\ (x \simapart z \imp x \simapart y \OR y
\simapart z)$ \ (we say $\simapart$ is \i{co-transitive}).

\defn A binary relation $\sim$ on a set $(A,=)$ or sharp set $(A,=,\apart)$ is
an \i{equivalence relation} iff

\blob $\forall x,y: A\ (x = y \imp x \sim y)$ \ (we say $\sim$ is
\i{reflexive})

\blob $\forall x,y: A\ (x \sim y \imp y \sim x)$ \ (we say $\sim$ is
\i{symmetric})

\blob $\forall x,y,z: A\ (x \sim y \and y \sim z \imp x \sim z)$
\ (we say $\sim$ is \i{transitive}).

\medskip\f
If $\simapart$ is a distinction relation then

\blob its negation, $\sim$, defined by $\forall x,y: A\ (x \sim y \iff
\NOT\, x \simapart y)$, is an equivalence relation

\blob $\sim$ and $\simapart$ are a conjugate pair of relations.

\subhead{0.6. Order}
I want to define order relations in such a way as to cover two very
different-looking cases:

\item{(i)} the order relation on real numbers, in which the strict order $<$ is
the primitive relation and the nonstrict order $\ge$ is defined as its negation;

\item{(ii)} the subset relation on sets, in which improper inclusion
$\subseteq$ is the more primitive relation and proper inclusion $\subset$ is
defined in terms of it.

\medskip\f
I encompass both cases by introducing a third relation $\lessdot$ in addition to
$<$ and $\le$. I also want to make a distinction between partial orders and
linear orders: for example, the order relation on the real numbers is a linear
order, even though there is no trichotomy law; the subset relation is merely a
partial order. In a linear order, $\lessdot$ coincides with $<$; in a partial
order, $<$ is stronger than $\lessdot$. See \S2.10 for examples of partial
orders in geometry.

\defn
A \i{partially ordered class} is a pair $(A,\lessdot)$ where $A$ is a class and
$\lessdot$ is a binary relation on it, such that

\blob $\forall x: A\ \NOT\, x \lessdot x$

\blob $\forall x,y,z: A\ (x \lessdot z \imp x \lessdot y \OR y \lessdot z)$.

\defn
A \i{partially ordered set} is a sextuple $(A,=,\apart,\lessdot,\le,<)$, where
$(A,\lessdot)$ is a partially ordered class and $=,\apart,\le,<$ are binary
relations on $A$, such that

\blob $\forall x,y: A\ (x \le y \iff \NOT\, y \lessdot x)$

\blob $\forall x,y: A\ (x = y \iff x \le y \and y \le x)$

\blob $\forall x,y: A\ (x \apart y \iff x \lessdot y \OR y \lessdot x)$

\blob $\forall x,y: A\ (x < y \iff x \le y \and x \lessdot y)$.

\medskip\f
It follows from these axioms that $(A,=,\apart)$ is a sharp set, $\lessdot$
respects apartness, $\le,<$ respect equality, and

\blob $\forall x,y: A\ x \le x$

\blob $\forall x,y,z: A\ (x \le y \and y \le z \imp x \le z)$

\blob $\forall x,y,z: A\ (x \le y \and y < z \imp x < z)$

\blob $\forall x,y,z: A\ (x < y \and y \le z \imp x < z)$

\blob $\forall x,y: A\ (x < y \imp x \le y)$

\blob $\forall x: A\ \NOT\, x < x$

\blob $\forall x,y,z: A\ \NOT(x < y \and y < x)$

\blob $\forall x,y,z: A\ (x < y \and y < z \imp x < z)$

\blob $\forall x,y: A\ (\NOT\NOT\,x \le y \imp x \le y)$

\blob $\forall x,y: A\ (x = y \iff x \le y \and \NOT\, x < y)$

\blob $\forall x,y: A\ (\NOT\NOT\, x < y \iff x \le y \and \NOT\, x=y)$.

\defn
A \i{linearly ordered class} is a pair $(A,\lessdot)$, where $A$ is a class and
$\lessdot$ is a binary relation on it, such that

\blob $\forall x,y: A\ \NOT(x \lessdot y \and y \lessdot x)$

\blob $\forall x,y,z: A\ (x \lessdot z \imp x \lessdot y \OR y \lessdot z)$.

\medskip\f
It follows from these axioms that $(A,\lessdot)$ is a partially ordered class
and

\blob $\forall x,y,z: A\ (x \lessdot y \and y \lessdot z \imp x \lessdot
z)$.

\defn
A \i{linearly ordered set} is a sextuple $(A,=,\apart,\lessdot,\le,<)$, where
$(A,\lessdot)$ is a linearly ordered class and $=,\apart,\le,<$ are binary
relations on $A$, such that

\blob $\forall x,y: A\ (x \le y \iff \NOT\, y \lessdot x)$

\blob $\forall x,y: A\ (x = y \iff x \le y \and y \le x)$

\blob $\forall x,y: A\ (x \apart y \iff x \lessdot y \OR y \lessdot x)$

\blob $\forall x,y: A\ (x < y \iff x \le y \and x \lessdot y)$.

\medskip\f
In any linearly ordered set $(A,=,\apart,\lessdot,\le,<)$,

\blob $<$ respects apartness

\blob $\forall x,y,z: A\ (x < z \imp x < y \OR y < z)$

\blob $\forall x,y:A\ (x < y \iff x \lessdot y)$.

\medskip\f
An equivalent definition is: a \i{linearly ordered set} is a partially ordered
set of the form $(A,{=,}{\apart,}\allowbreak{<,}\allowbreak{\le,}<)$, i.e., a
partially ordered set in which the same relation plays the role of $\lessdot$
and $<$.

To verify that a sextuple of the form $(A,=,\apart,<,\le,<)$ is a linearly
ordered set it is necessary and sufficient to check that

\blob $\forall x,y: A\ \NOT(x < y \and y < x)$

\blob $\forall x,y,z: A\ (x < z \imp x < y \OR y < z)$

\blob $\forall x,y: A\ (x \le y \iff \NOT\, y < x)$

\blob $\forall x,y: A\ (x = y \iff x \le y \and y \le x)$

\blob $\forall x,y: A\ (x \apart y \iff x < y \OR y < x)$.

\smallskip\f
(This is usually the easiest version of the definition to check.)

\medskip\f
Define $<$ as the converse of $>$; their negations are $\not<$ and $\not>$.
Define $\ge$ as the converse of $\le$. The negation of $=$ is $\ne$.

Instead of \ic{$(A,\lessdot)$ is a linearly ordered class} we may say
\ic{$\lessdot$ is a linear order on $A$}, and similarly for partial order.

\theorem 0.7. For any linearly ordered set $(A,=,\apart,<,\le,<)$,
and any terms $X,Y$ denoting elements of $A$, and any proposition $B$, the
following inferences are constructively valid.

\medskip

\item{(i)}
$\displaystyle\frac{X < Y \imp \NOT B \qquad X = Y \imp \NOT B \qquad Y < X \imp
\NOT B}{\NOT B}$

\medskip

\item{(ii)}
$\displaystyle\frac{X < Y \imp \NOT B \qquad X = Y \imp \NOT B}{X \le Y \imp
\NOT B}$

\medskip

\item{(iii)} $\NOT\NOT(X \le Y \OR Y \le X)$

\medskip

\item{(iv)}
$\displaystyle\frac{X \le Y \imp \NOT B \qquad Y \le X \imp \NOT B}{\NOT B}$

\indentedlayout{

\proof

(i)

Suppose $X < Y \imp \NOT B$ and $X = Y \imp \NOT B$ and $Y < X \imp \NOT B$.

\ind Suppose $B$.

\iind Then $\NOT X < Y$ and $\NOT Y < X$,

\iind so $Y \le X$ and $X \le Y$,

\iind so $X = Y$,

\iind so $\NOT B$,

\iind contrary to hypothesis.

\ind This shows that $\NOT B$.

This shows that if $X < Y \imp \NOT B$ and $X = Y \imp \NOT B$ and $Y < X \imp
\NOT B$ then $\NOT B$.

\medbreak

(ii)

Suppose $X < Y \imp \NOT B$ and $X = Y \imp \NOT B$.

\ind Suppose $X \le Y$ and $B$.

\iind Since $X < Y \imp \NOT B$ this implies $\NOT\, X < Y$,

\iind so $Y \le X$,

\iind so $X = Y$,

\iind so $\NOT B$,

\iind contrary to hypothesis.

\ind This shows that $X \le Y \imp \NOT B$.

This shows that if $X < Y \imp \NOT B$ and $X = Y \imp \NOT B$ then $X \le Y
\imp \NOT B$.

\medbreak

(iii)

Suppose $\NOT(X \le Y \OR Y \le X)$.

\ind Then $\NOT X \le Y$ and $\NOT Y \le X$.

\ind Now, $\NOT X \le Y$ means $\NOT\NOT Y \lessdot X$, which is equivalent to
$\NOT\NOT Y < X$,

\ind which is equivalent to $Y \le X \and \NOT Y = X$;

\ind but this contradicts $\NOT Y \le X$.

This shows that $\NOT\NOT(X \le Y \OR Y \le X)$.

\medbreak

(iv)

Suppose $X \le Y \imp \NOT B$ and $Y \le X \imp \NOT B$.

\ind Then $X \le Y \OR Y \le X \imp \NOT B$,

\ind so, contraposing twice, $\NOT\NOT(X \le Y \OR Y \le X) \imp \NOT B$,

\ind so, by part~(iii), $\NOT B$.

This shows that if $X \le Y \imp \NOT B$ and $Y \le X \imp \NOT B$ then $\NOT
B$. \qed }

\subhead{0.7. Functions}
Given classes $A$ and $B$ (or sets or sharp sets), a \i{function} $f:A\to B$ is
a method of assigning to any argument $x: A$ a value $f(x) : B$.

The following definitions apply to functions between sets or sharp sets; the
ones involving $\apart$ apply only to functions between sharp sets.

\blob $f:A\to B$ \i{respects equality} iff
$\forall u,v: A\ (u = v \imp f(u) = f(v))$.

\blob $f:A\to B$ \i{respects apartness} iff
$\forall u,v: A\ (f(u) \apart f(v) \imp u \apart v)$.

\medskip\f
If $f$ respects apartness then it respects equality.

\blob $f:A\to B$ is \i{negatively injective} (or \i{one-to-one}) iff
$\forall u,v: A\ (f(u)=f(v) \imp u = v)$.

\blob $f:A\to B$ is \i{positively injective} (or \i{two-to-two}) iff
$\forall u,v: A\ (u \apart v \imp f(u) \apart f(v))$.

\medskip\f
If $f$ is positively injective then it is negatively injective.

\blob
$f:A\to B$ is \i{surjective} iff $\forall y: B\ \exists x: A\ f(x) = y$.

\blob Equality for functions $f,g:A\to B$ is defined by
$f = g \iff \forall x: A\ f(x) = g(x)$.

\blob Apartness for functions $f,g:A\to B$ is defined by
$f \apart g \iff \exists x: A\ f(x) \apart g(x)$.

\medskip\f
If $F$ is the class of all functions $A\to (B,=)$ then $(F,=)$ is a set. If $F$
is the class of all functions $A\to (B,=,\apart)$ then $(F,=,\apart)$ is a sharp
set.

\blob
The \i{identity function}, $id_A:A\to A$, on a class $A$, is defined by $\forall
x: A\ id_A(x) \equiv x$.

\blob
The \i{composition} of functions $f:B\to C$ and $g:A \to B$ is the function $f
\circ g:A\to C$ defined by $\forall x: A\ (f \circ g)(x) \equiv f(g(x))$.

\blob
Functions $f:A\to B$ and $g:B\to A$ are \i{inverses} of each other iff $f \circ
g = id_B$ and $g \circ f = id_A$.

\blob A function $f:A\to B$ is \i{negatively bijective}, or a \i{negative
bijection}, iff it respects equality, is negatively injective, and is
surjective, equivalently iff it has an inverse that respects equality and is
negatively injective.

\blob A function $f:A\to B$ is \i{positively bijective}, or a \i{positive
bijection}, iff it respects apartness, is positively injective, and is
surjective, equivalently iff it has an inverse that respects apartness and is
positively injective.

\medskip\f
If $f$ is positively bijective then it is negatively bijective.

\subhead{0.8. Order homomorphisms, monomorphisms and isomorphisms}

\defn An \i{order homomorphism} between partially ordered classes
$(A,\lessdot_1)$ and ${(B,\lessdot_2)}$, or between partially ordered sets
$(A,=_1,\apart_1,\lessdot_1,\le_1,<_1)$ and
$(B,=_2,{\apart_2},{\lessdot_2,}\allowbreak {\le_2,}<_2)$, is a function $f:A\to
B$ such that

\blob $\forall x,y: A\ (f(x) \lessdot_2 f(y) \imp x \lessdot_1 y)$.

\medskip\f
In the case of partially ordered sets it then follows that

\blob $\forall x,y: A\ (x \le_1 y \imp f(x) \le_2 f(y))$

\blob $\forall x,y: A\ (x =_1 y \imp f(x) =_2 f(y))$ \quad ($f$ respects
equality)

\blob $\forall x,y: A\ (f(x) \apart_2 f(y) \imp x \apart_1 y)$ \quad ($f$
respects apartness).

\medskip\f
In the case of linearly ordered sets it also follows that

\blob $\forall x,y: A\ (f(x) <_2 f(y) \imp x <_1 y)$.

\defn An \i{order monomorphism} between partially ordered classes
$(A,\lessdot_1)$ and ${(B,\lessdot_2)}$, or between partially ordered sets
$(A,=_1,\apart_1,\lessdot_1,\le_1,<_1)$ and
$(B,=_2,\apart_2,\lessdot_2,\allowbreak \le_2,<_2)$, is a function $f:A\to B$
such that

\blob $\forall x,y: A\ (f(x) \lessdot_2 f(y) \iff x \lessdot_1 y)$.

\medskip\f
In the case of partially ordered sets it then follows that

\blob $\forall x,y: A\ (x \le_1 y \iff f(x) \le_2 f(y))$

\blob $\forall x,y: A\ (x =_1 y \iff f(x) =_2 f(y))$ \quad ($f$ respects
equality and is negatively injective)

\blob $\forall x,y: A\ (f(x) \apart_2 f(y) \iff x \apart_1 y)$ \quad ($f$
respects apartness and is positively injective)

\blob $\forall x,y: A\ (f(x) <_2 f(y) \iff x <_1 y)$.

\medskip\f
An order homomorphism between linearly ordered sets is an order monomorphism iff
it is positively injective.

\defn An \i{order isomorphism} between partially ordered sets is a positively
bijective order homomorphism, or equivalently an order homomorphism with an
inverse function that is also an order homomorphism.

\subhead{0.9. Countable sets}
A set is \i{countable} iff it has a bijection to $\N$. We have the following
basic countable sets.

\blob The set of natural numbers, $\N = \{0,1,2,\ldots\}$.

\blob The set of integers, $\Z$.

\blob The set of dyadic rational numbers, $\D = \medcomp{\frac n{2^k}}{n : \Z
\and k : \N}$.

\blob The set of rational numbers, $\Q$.

\medskip\f
These are sharp sets (equality is decidable and apartness is inequality). The
usual decidable order relation makes them linearly ordered sets. The usual
arithmetic functions respect apartness.

We define subsets such as $\Z^+$, $\Z^{\ne0}$, $\Q^+$, $\Q^{\ge0}$ in the
obvious way.

A \i{sequence} in a class, set or sharp set $A$ is a function of type $\N\to A$.
We shall use sequence notation: i.e., if $x:\N\to A$ and $n:\N$ then $x_n \equiv
x(n)$.

\def\los#1{({#1,}\,\allowbreak{=,}\,\allowbreak{\apart,}\,\allowbreak{<,}\,\allowbreak{\le,}\,\allowbreak{<})}

\subhead{0.10. Ordered abelian groups (oags)}

\defn An \i{ordered abelian group (oag)} is an octuple $\oag{}$, where
$\los{\R}$ is a linearly ordered set, $0:\R$, and $+:\R\times\R\to\R$ and
$-:\R\to\R$ are functions, such that

\item{$(\alpha)$} $\forall x,y:\R\ x+y = y+x$

\item{$(\beta)$} $\forall x,y,z:\R\ x+(y+z)=(x+y)+z$

\item{$(\gamma)$} $\forall x:\R\ x+0 = x$

\item{$(\delta)$} $\forall x:\R\ x+(-x) = 0$

\item{$(\epsilon)$} $\forall x,y,z:\R\ (x+z < y+z \imp x < y)$

\defn The \i{oag of dyadic rational numbers} is $\Cal D \equiv
(\D,=,\apart,<,\le,0,+,-)$, where $\D$ is the class of dyadic rational numbers
and $=,\apart,<,\le,0,+,-,\times$ are defined as usual for rational numbers.

\defn In any oag $\oag{}$, define the \i{subtraction} function $-:\R\to\R$ by
$$ \forall x,y:\R\ x-y \equiv x+(-y). $$

\theorem 0.8. In any oag $\oag{}$,

\item{(i)} $\forall x,y,z:\R\ (x < y \iff x+z < y+z)$

\item{(ii)} $\forall x,y,z:\R\ (x \le y \iff x+z \le y+z)$

\item{(iii)} $\forall x,y,z:\R\ (x \apart y \iff x+z \apart y+z)$

\item{(iv)} $\forall x,y,z:\R\ (x = y \iff x+z = y+z)$

\item{(v)} $\forall x,y:\R\ (-x > -y \iff x < y)$

\item{(vi)} $\forall x,y:\R\ (-x \ge -y \iff x \le y)$

\item{(vii)} $\forall x,y:\R\ (x > 0 \and y > 0 \imp x+y > 0)$

\item{(viii)} $\forall x,y:\R\ (x > 0 \and y \ge 0 \imp x+y > 0)$

\item{(ix)} $\forall x,y:\R\ (x \ge 0 \and y \ge 0 \imp x+y \ge 0)$

\item{(x)} $\forall x,y:\R\ (x+x \le y+y \iff x \le y)$

\item{(xi)} $\forall x,y,x',y':\R\ (x+y < x'+y' \imp x < x' \OR y < y')$

\item{(xii)} $\forall x,y,x',y':\R\ (x+y \apart x'+y' \imp x \apart x' \OR y
\apart y')$

\item{(xiii)} $\forall x,y:\R\ (y = -x \iff x+y = 0)$

\item{(xiv)} $-0 = 0$

\item{(xv)} $\forall x:\R\ -(-x) = x$

\item{(xvi)} $\forall x,y:\R\ -(x+y)=(-x)+(-y)$

\indentedlayout{

\skip\proof

(i)

First note that condition~$(\epsilon)$ implies $\forall x,y,z\ (x=y \imp
x+z=y+z)$.

Consider any $x,y,z:\R$.

\ind By condition~$(\epsilon)$ $x+z < y+z \imp x < y$
and $(x+z)+(-z) < (y+z)+(-z) \imp x+z < y+z$,

\ind but $x = x+0 = x+(z+(-z)) = (x+z)+(-z)$ and
$y = y+0 = y+(z+(-z)) = (y+z)+(-z)$,

\ind so $x < y \imp x+z < y+z$.

This shows that $\forall x,y,z:\R\ (x < y \iff x+z < y+z)$.

\medbreak

(ii) follows from part~(i) by contraposition.

\medbreak

(iii) follows directly from part~(i).

\medbreak

(iv) follows from part~(iii) by contraposition.

\medbreak

(v)

Consider any $x,y:\R$.

\ind By part~(i) $-y < -x \iff -y+(x+y) < -x+(x+y)$,

\ind i.e., $-y < -x \iff x < y$.

This shows that $\forall x,y:\R\ (-x > -y \iff x < y)$.

\medbreak

(vi) follows from part~(v) by contraposition.

\medbreak

(vii)

Consider any $x,y:\R$ such that $x > 0$ and $y > 0$.

\ind By part~(i) and conditions~$(\gamma,\alpha)$, $x+y > 0+y = y > 0$.

This shows that $\forall x,y:\R\ (x > 0 \and y > 0 \imp x+y > 0)$.

\medbreak

(viii)

Consider any $x,y:\R$ such that $x > 0$ and $y \ge 0$.

\ind By part~(i) and conditions~$(\gamma,\alpha)$, $x+y > 0+y = y \ge 0$.

This shows that $\forall x,y:\R\ (x > 0 \and y \ge 0 \imp x+y > 0)$.

\medbreak

(ix)

Consider any $x,y:\R$ such that $x,y \ge 0$.

\ind By part~(ii) and conditions~$(\gamma,\alpha)$, $x+y \ge 0+y = y \ge 0$.

This shows that $\forall x,y:\R\ (x \ge 0 \and y \ge 0 \imp x+y \ge 0)$.

\medbreak

(x)

By part~(i) $\forall x,y:\R\ (y < x \imp y+y < x+y < x+x)$,

so by contraposition $\forall x,y:\R\ (x+x \le y+y \imp x \le y)$.

By part~(ii) $\forall x,y:\R\ (x \le y \imp x+x \le y+x \le y+y)$.

Hence $\forall x,y:\R\ (x+x \le y+y \iff x \le y)$.

\medbreak

(xi)

Consider any $x,y,x',y':\R$ such that $x+y < x'+y'$.

\ind Since $(\R,<)$ is a linearly ordered class, $x+y < x'+y \OR x'+y < x'+y'$,

\ind so $x < x' \OR y < y'$.

This shows that $\forall x,y,x',y':\R\ (x+y < x'+y' \imp x < x' \OR y < y')$

\medbreak

(xii) follows from part~(xi).

\medbreak

(xiii)

Consider any $x,y:\R$.

\ind Suppose $y = -x$.

\iind By condition~$(\delta)$ and part~(iv), $x+y = x+(-x) = 0$.

\ind This shows that $y = -x \imp x+y = 0$.

\ind Conversely, suppose $x+y=0$.

\iind By conditions~($\alpha$--$\delta$) and part~(iv), $y = y + 0
= 0+y = x+(-x)+y = -x+x+y = -x+0 = -x$.

\ind This shows that $x+y=0 \imp y = -x$.

This shows that $\forall x,y:\R\ (y = -x \iff x+y = 0)$.

\medbreak

(xiv)

Condition~($\gamma$) gives $0+0 = 0$,

so by part~(xiii) $-0 = 0$.

\medbreak

(xv)

Consider any $x:\R$.

\ind By conditions~$(\alpha,\delta)$, $-x+x = x+(-x) = 0$,

\ind so by part~(xiii) $x=-(-x)$.

This shows that $\forall x:\R\ -(-x) = x$.

\medbreak

(xvi)

Consider any $x,y:\R$.

\ind By conditions~$(\alpha,\beta,\delta)$ and part~(iv),
$(x+y)+((-x)+(-y)) = x+(-x)+y+(-y) = 0+0 = 0$,

\ind so by part~(xiii) $(-x)+(-y) = -(x+y)$.

This shows that $\forall x,y:\R\ -(x+y)=(-x)+(-y)$. \qed }

\defn A \i{positive element} of an oag $\oag{}$ is an element $x : \R$
such that $x > 0$.

\defn An oag $\oag{}$ is \i{substantial} iff $\exists x,y:\R\ x \apart
y$ iff $\exists x:\R\ x \apart 0$ iff $\exists x:\R\ x > 0$.

\smallskip\f
(These three criteria are equivalent by theorem~0.8(iii,v,xiv).)

\theorem 0.9. In any substantial oag $\oag{}$,

\item{(i)} $\forall x_1,\ldots x_n:\R\ \exists y:\R\ x_1,\ldots x_n < y$,

\item{(ii)} $\forall x_1,\ldots x_n:\R\ \exists y:\R\ y < x_1,\ldots x_n$.

\indentedlayout{

\proof

(i)

Consider any substantial oag $\oag{}$.

\ind Define an inductive hypothesis $P_n$, for any $n \ge 1$, as \newline
$\forall x_1,\ldots x_n:\R\ \exists y:\R\ x_1,\ldots x_n < y$.

\ind Consider any $x_1:\R$.

\iind Since the oag is substantial choose $z>0$.

\iind Then $x_1 < x_1+z$,

\iind so $\exists y:\R\ x_1 < y$.

\ind This shows that $\forall x_1:\R\ \exists y:\R\ x_1 < y$, which is $P_1$.

\ind Consider any $n\ge 1$ such that $P_n$ holds.

\iind Consider any $x_1,\ldots x_{n+1}:\R$.

\iiind By $P_n$ choose $y_0:\R$ such that $x_1,\ldots x_n < y_0$.

\iiind For each $i:\set{1,\ldots n}$ we have $x_i < x_{n+1} \OR x_{n+1} < y_0$.

\iiind Hence $x_1,\ldots x_n < x_{n+1} \OR x_{n+1} < y_0$.

\iiind Suppose $x_1,\ldots x_n < x_{n+1}$.

\iiiind By $P_1$ choose $y:\R$ such that $x_{n+1} < y$.

\iiiind This gives $x_1,\ldots x_{n+1} < y$,

\iiiind so $\exists y:\R\ x_1,\ldots x_{n+1} < y$.

\iiind This shows that $x_1,\ldots x_n < x_{n+1} \imp \exists y:\R\
x_1,\ldots x_{n+1} < y$.

\iiind Suppose $x_{n+1} < y_0$.

\iiiind Then $x_1,\ldots x_{n+1} < y_0$,

\iiiind so $\exists y:\R\ x_1,\ldots x_{n+1} < y$.

\iiind This shows that $x_{n+1} < y \imp \exists y:\R\ x_1,\ldots x_{n+1} <
y$.

\iiind Thus in both cases $\exists y:\R\ x_1,\ldots x_{n+1} < y$.

\iind This shows that $\forall x_1,\ldots x_{n+1}:\R\ \exists y:\R\
x_1,\ldots x_{n+1} < y$, i.e., $P_{n+1}$.

\ind This shows that $\forall n\ge 1\ (P_n \imp P_{n+1})$.

\ind Hence by induction $\forall n\ge 1\ P_n$.

This proves part~(i).

\medbreak

(ii) is similar. \qed }

\defn An oag $\oag{}$ is said to \i{have halves}, or to be an oag \i{with
halves}, iff $\forall x:\R\ \exists y:\R\ y+y = x$.

\theorem 0.10. In any oag $\oag{}$ with halves,

\item{(i)} $\forall x,y:\R\ (x+x < y+y \iff x < y)$

\item{(ii)} $\forall x:\R\ \exists!y:\R\ y+y = x$

\item{(iii)} $\forall x_1,\ldots x_m,z_1,\ldots z_n:\R\ (x_1,\ldots
x_m < z_1,\ldots z_n \imp \exists y:\R\ x_1,\ldots x_m < y < z_1,\ldots z_n)$.

\medskip\f
(Parts~(i,ii) mean that the doubling function is an order isomorphism from
$\oag{}$ to itself. The $y$ such that $y+y = x$ will be called $\frac x2$.)

\indentedlayout{

\proof

Consider any oag $\oag{}$ with halves.

\ind (i,ii) follow by theorem~0.8(i,xi).

\medbreak

\ind (iii)

\ind Define an inductive hypothesis, $P_{mn}$, for any $m,n \ge 1$, as
$\forall x_1,\ldots x_m,z_1,\ldots z_n:\R\ (x_1,\ldots x_m < z_1,\ldots z_n \imp
\exists y:\R\ x_1,\ldots x_m < y < z_1,\ldots z_n)$.

\ind Consider any $x_1,z_1:\R$ such that $x_1 < z_1$.

\iind Since the oag has halves choose $y \equiv \frac{x_1 + z_1}2$.

\iind Now $x_1 + x_1 < x_1 + z_1 < z_1 + z_1$,

\iind i.e., $x_1 + x_1 < y + y < z_1 + z_1$,

\iind so by part~(i) $x_1 < y < z_1$.

\iind Thus $\exists y:\R\ x_1 < y < z_1$.

\ind This shows that $\forall x_1,z_1:\R\ (x_1 < z_1 \imp \exists y:\R\ x_1 <
y < z_1)$, which is $P_{11}$.

\ind Consider any $m,n \ge 1$ such that $P_{1n}$ and $P_{mn}$ hold.

\iind Consider any $x_1,\ldots x_{m+1},z_1,\ldots z_n:\R$ such that
$x_1,\ldots x_{m+1} < z_1,\ldots z_n$.

\iiind By $P_{mn}$ choose $y_0:\R$ such that
$x_1,\ldots x_m < y_0 < z_1,\ldots z_n$.

\iiind For each $i:\set{1,\ldots m}$ we have $x_i < x_{m+1} \OR x_{m+1} <
y_0$.

\iiind Hence $x_1,\ldots x_m < x_{m+1} \OR x_{m+1} <
y_0$.

\iiind Suppose $x_1,\ldots x_m < x_{m+1}$.

\iiiind By $P_{1n}$ choose $y:\R$ such that $x_{m+1} < y < z_1,\ldots z_n$.

\iiiind Then $x_1,\ldots x_{m+1} < y < z_1,\ldots z_n$.

\iiiind Thus $\exists y:\R\ x_1,\ldots x_{m+1} < y < z_1,\ldots z_n$.

\iiind This shows that $x_1,\ldots x_m < x_{m+1} \imp
\exists y:\R\ x_1,\ldots x_{m+1} < y < z_1,\ldots z_n$.

\iiind Suppose $x_{m+1} < y_0$.

\iiiind Then $x_1,\ldots x_{m+1} < y_0 < z_1,\ldots z_n$.

\iiiind Thus $\exists y:\R\ x_1,\ldots x_{m+1} < y < z_1,\ldots z_n$.

\iiind This shows that $x_{m+1} < y_0 \imp
\exists y:\R\ x_1,\ldots x_{m+1} < y < z_1,\ldots z_n$.

\iiind Thus in both cases $\exists y:\R\ x_1,\ldots x_{m+1} < y < z_1,\ldots
z_n$.

\iind This shows that $\forall x_1,\ldots x_{m+1},z_1,\ldots z_n\ (x_1,\ldots
x_{m+1} < z_1,\ldots z_n \imp \exists y:\R\ x_1,\ldots x_{m+1} < y < z_1,\ldots
z_n)$,

\iind i.e., $P_{m+1,n}$.

\ind This shows that $\forall m,n\ge 1\ (P_{1n} \and P_{mn} \imp P_{m+1,n})$.

\ind Similarly we show $\forall m,n\ge 1\ (P_{m1} \and P_{mn} \imp P_{m,n+1})$.

\ind Hence by induction $\forall m,n\ge 1\ P_{mn}$, which is part~(iii).

This proves the theorem. \qed }

\subhead{0.11. Homomorphisms of ordered abelian groups}

\defn A \i{homomorphism} $f:\oag{_1}\to\oag{_2}$, where $\oag{_1}$ and
$\oag{_2}$ are oags, is a function $f:\R_1\to\R_2$ such that

\blob $\forall x,y:\R_1\ (f(x) <_2 f(y) \imp x <_1 y)$

\blob $\forall x,y:\R_1\ f(x+_1y) =_2 f(x) +_2 f(y)$.

\medskip\f
For any oag $\Cal R\equiv \oag{}$, the \i{identity homomorphism} $id_\R:\Cal
R\to\Cal R$ is the identity function on $\R$.

\theorem 0.11. If $f:\oag{_1}\to\oag{_2}$ is a homomorphism between oags then

\item{(i)} $f(0_1) =_2 0_2$

\item{(ii)} $\forall x:\R_1\ f((-_1)x) =_2 (-_2) f(x)$

\item{(iii)} $f$ respects apartness.

\indentedlayout{

\skip\proof (I shall drop the subscripts on the relation and function symbols.)

(i)

Now, $f(0_1)+f(0_1) = f(0_1+0_1) = f(0_1) = 0_2+f(0_1)$,

so by theorem~0.8(iv) $f(0_1) = 0_2$.

\medbreak

(ii)

Consider any $x:\R_1$.

\ind Then $f(x) + f(-x) = f(x+(-x)) = f(0_1) = 0_2$,

\ind so by theorem~0.8(xiii) $f(-x) = -f(x)$.

This shows that $\forall x:\R_1\ f(-x) = -f(x)$.

\medbreak

(iii) follows immediately from the condition $\forall x,y:\R_1\ (f(x) <_2 f(y)
\imp x <_1 y)$. \qed }

\defn A \i{monomorphism} between oags is a positively injective
homomorphism.

\theorem 0.12. Any function between oags is a monomorphism iff it satisfies the
conditions

\item{(a)} $\forall x,y:\R_1\ (f(x) <_2 f(y) \iff x <_1 y)$

\item{(b)} $\forall x,y:\R_1\ f(x+_1y) =_2 f(x) +_2 f(y)$.

\indentedlayout{

\skip\proof

Consider any function $f:\R_1\to\R_2$, where $\oag{_1}$ and $\oag{_2}$ are oags.
(I shall drop the subscripts on the relation symbols.)

\ind Suppose $f$ is a monomorphism.

\iind Consider any $x,y:\R_1$ such that $x < y$.

\iiind Then $x \apart y$, so $f(x) \apart f(y)$,

\iiind so $f(x) < f(y) \OR f(y) < f(x)$.

\iiind If $f(y) < f(x)$ then $y < x$, which is not so.

\iiind So in fact $f(x) < f(y)$.

\iind This shows that $\forall x,y:\R_1\ (x < y \imp f(x) < f(y))$.

\iind This, together with the conditions for a homomorphism, gives
conditions~(a,b).

\ind This shows that any monomorphism satisfies conditions~(a,b).

\ind Conversely, if $f$ satisfies conditions~(a,b) then it is a homomorphism
and is positively injective, and so is a monomorphism.

This proves the theorem. \qed }

\defn An \i{isomorphism} between oags is a positively bijective homomorphism,
or equivalently a homomorphism with an inverse function that is also a
homomorphism.

\theorem 0.13.

\item{(i)} If $f:\Cal R_2\to \Cal R_3$ and $g:\Cal R_1\to\Cal R_2$ are
homomorphisms then $f \circ g:\Cal R_1\to\Cal R_3$ is a homomorphism.

\item{(ii)} If $f:\Cal R_2\to \Cal R_1$ is a monomorphism and
$g:\Cal R_1\to\Cal R_2$ is a homomorphism, and $f \circ g = id_{\Cal R_1}$, then
$g \circ f = id_{\Cal R_2}$.

\item{(iii)} If $f$ is an isomorphism then its inverse function is unique and
is also an isomorphism.

\indentedlayout{

\skip\proof

(i) is immediate.

\medbreak

(ii)

Consider any monomorphism $f:\Cal R_2\to \Cal R_1$ and homomorphism $g:\Cal
R_1\to\Cal R_2$ such that $f \circ g = id_{\Cal R_1}$, where $\Cal
R_2\equiv\oag{_2}$.

\ind Consider any $x:\R_2$.

\iind Then $f(g(f(x))) =_1 f(x)$,

\iind so since $f$ is positively injective $g(f(x)) =_2 x$.

\ind This shows that $g \circ f = id_{\Cal R_2}$.

This proves part~(ii).

\medbreak

(iii)

Consider any isomorphism $f:\Cal R_1\to\Cal R_2$, where $\Cal R_1 \equiv
\oag{_1}$ and $\Cal R_2 \equiv \oag{_2}$.

\ind Consider any inverse functions $g,g':\Cal R_2\to\Cal R_1$.

\iind Then $f \circ g' = id_{\Cal R_2}$ and $g \circ f = id_{\Cal R_1}$,

\iind so $g = g \circ f \circ g' = g'$.

\ind This shows that the inverse function is unique.

\ind Choose the inverse homomorphism $g:\Cal R_2\to\Cal R_1$.

\ind Then $f \circ g = id_{\Cal R_2}$ and $g \circ f = id_{\Cal R_1}$,

\ind so $g$ has an inverse function, namely $f$, that is a homomorphism,

\ind i.e., $g$ is an isomorphism.

This shows that the inverse function of an isomorphism is unique and an
isomorphism. \qed }

\local{

\medbreak\f
The following theorem is useful when verifying homomorphisms in geometry
involving the oag $\Cal P_{0,1}(l)$ consisting of the points of a line $l$ (see
\S4.13).

}

\theorem 0.14. If $\oag{_1}$ and $\oag{_2}$ are oags, and $f:\R_1\to\R_2$ is a
function such that

\item{} $f(0_1) = 0_2$

\item{} $\forall x,y:\R_1\ (f(x) <_2 f(y) \imp x <_1 y)$

\item{} $\forall x,x',y,y':\R_1\ (x <_1 x' \and y <_1 y' \and x' -_1 x =_1
y' -_1 y \imp f(x') -_2 f(x) =_2 f(y') -_2 f(y))$

\smallskip\f
then $f$ is a homomorphism.

\indentedlayout{

\proof (I shall drop the subscripts on the relation and function symbols.)

Consider any $x,y:\R_1$.

\ind Suppose $0_1 < x$.

\iind Then $y < x+y$,

\iind and $x-0_1 = (x+y)-y$,

\iind so by hypothesis this implies $f(x)-f(0_1) = f(x+y)-f(y)$,

\iind so $f(x+y) = f(x)+f(y)$.

\ind This shows that $0_1 < x \imp f(x+y) = f(x)+f(y)$.

\ind Suppose $x < 0_1$.

\iind Then $x+y < y$,

\iind and $0_1-x = y-(x+y)$,

\iind so by hypothesis this implies $f(0_1)-f(x) = f(y)-f(x+y)$,

\iind so $f(x+y) = f(x)+f(y)$.

\ind This shows that $x < 0_1 \imp f(x+y) = f(x)+f(y)$.

\ind If $x = 0_1$ then $f(x+y) = f(y) = 0_2+f(y) = f(x)+f(y)$.

\ind Hence by theorem~0.7(i) $f(x+y) = f(x)+f(y)$.

This shows that $\forall x,y:\R_1\ f(x+y) = f(x)+f(y)$.

Thus $f$ is a homomorphism. \qed }

\theorem 0.15. For any oag $\Cal R$ with halves, and any positive element
$1$ of $\Cal R$, there exists a unique homomorphism $\rat\cdot:\Cal D\to\Cal R$
such that $\rat 1 = 1$.

Moreover, $\rat\cdot:\Cal D\to\Cal R$ is a monomorphism.

\indentedlayout{

\proof

We have $\Cal R\equiv\oag{}$ and $1 > 0$.

For every $k:\N$ and $n:\Z$, define a point $a_k^n:\R$ by
$$\eqalign{
\forall k:\N\ & a_k^0 \equiv 0 \cr
& a_0^1 \equiv 1 \cr
\forall k:\N\ & a_{k+1}^1 \equiv \tfrac{a_k^1}2 \cr
\forall k:\N\ \forall n\g 0\ & a_k^{n+1} \equiv a_k^n + a_k^1 \cr
\forall k:\N\ \forall n\g 0\ & a_k^{-n} \equiv -a_k^n.
}$$

Define a function $\rat\cdot:\D\to\R$ by $\forall k:\N\ \forall n:\Z\
\medrat{\tfrac n{2^k}} = a_k^n$.

It is easy to check that this is a monomorphism and the unique homomorphism such
that $\rat 1 = 1$. \qed }

\medskip\f
The monomorphism $\rat\cdot:\Cal D\to\Cal R$ is said to be \i{induced} by the
oag with halves $\Cal R \equiv \oag{}$ and the positive element $1$.

\theorem 0.16. If $f:\Cal R_1\to\Cal R_2$ is a homomorphism, where $\Cal R_1$
and $\Cal R_2$ are oags with halves, and $1_1$ and $1_2$ are positive elements
of $\Cal R_1$ and $\Cal R_2$, with induced monomorphisms $\rat\cdot_1:\Cal
D\to\Cal R_1$ and $\rat\cdot_2:\Cal D\to\Cal R_2$, such that $f(1_1) =_2 1_2$,
then $f \circ \rat\cdot_1 = \rat\cdot_2$.

\indentedlayout{

\proof

By theorem~0.13(i) $f \circ \rat\cdot_1: \Cal D\to\Cal R_2$ is a homomorphism,

with $(f \circ \rat\cdot_1)(1) =_2 f(\rat 1_1) =_2 f(1_1) =_2 1_2$,

so by the uniqueness part of theorem~0.15 $f \circ \rat\cdot_1 = \rat\cdot_2$.
\qed }

\subhead{0.12. Archimedean ordered abelian groups with halves}

\defn An oag $\oag{}$ with halves is \i{Archimedean} (with respect to a choice
of positive element $1:\R$) iff

\item{(a)} $\forall q:\D\ \forall x:\R\ (\rat q < x \imp \exists r:\D\ (q < r
\and \rat r < x))$,

\item{(b)} $\forall x:\R\ \exists q:\D\ x < \rat q$,

\smallskip\f
where $\rat\cdot$ is the monomorphism induced by the oag and $1$.

\theorem 0.17. For any substantial oag with halves, whether it is
Archimedean is independent of the choice of the positive element $1$.

\indentedlayout{

\skip\proof

Consider any substantial oag with halves $\Cal R\equiv\oag{}$.

\ind Consider any positive elements $1,1'$ of $\Cal R$.

\iind Define the monomorphisms $\rat\cdot:\D\to\R$ and $\rat\cdot':\D\to\R$
induced by $\Cal R$ and $1$, and by $\Cal R$ and $1'$, respectively.

\iind Suppose the oag is Archimedean with respect to $1$.

\iiind By Archimedean condition (b) choose $s : \D$ such that $1' < \rat s$.

\iiind Choose $K : \N$ such that $s \le 2^K$.

\iiind Then $\rat 1' = 1' < \rat s \le \rat{2^K}$,

\iiind so by induction $\forall n:\Z^+\ \rat n' < \rat{2^Kn}$,

\iiind so by induction using theorem~0.10(i)
$\forall n:\Z^+\ \forall k:\N\ \medrat{\frac n{2^k}}' < \rat{2^K\frac n{2^k}}$,

\iiind i.e., $\forall q:\D^+\ \rat q' < \rat{2^Kq}$,

\iiind so $\forall r:\D^+\ \medrat{\frac r{2^K}}' < \rat r$.

\iiind Consider any $q:\D$ and any $x:\R$ such that $\rat q' < x$.

\iiiind Then $0 < x - \rat q'$,

\iiiind so by Archimedean condition~(a) choose $r:\D^+$ such that $\rat r < x -
\rat q'$.

\iiiind Then $\medrat{\frac r{2^K}}' < \rat r < x - \rat q'$,

\iiiind so $\medrat{q+\frac r{2^K}}' < x$,

\iiiind so $\exists u:\D\ (q < u \and \rat u' < x)$.

\iiind This shows that $\forall q:\D\ \forall x:\R\ (\rat q' < x \imp
\exists u:\D\ (q < u \and \rat u' < x))$,

\iiind i.e., the oag satisfies Archimedean condition~(a) with respect to $1'$.

\iiind We have $0 < 1'$,

\iiind so by Archimedean condition~(a) choose $s = \frac u{2^k} : \D^+$ such
that $\rat s < 1'$.

\iiind Then $\medrat{\frac1{2^k}} \le \rat s < 1' = \rat 1'$,

\iiind so by induction $\forall m:\Z^+\ \medrat{\frac m{2^k}} < \rat m'$,

\iiind and so $\forall n:\Z^+\ \rat n < \rat{2^kn}'$.

\iiind Consider any $x:\R$.

\iiiind By Archimedean condition~(b) choose $r:\D$ such that $x < \rat r$.

\iiiind Choose a positive integer $n \ge r$.

\iiiind Then $x < \rat r \le \rat n < \rat{2^kn}'$,

\iiiind so $\exists q:\D\ x < \rat q'$.

\iiind This shows that $\forall x:\R\ \exists q:\D\ x < \rat q'$,

\iiind i.e., the oag satisfies Archimedean condition~(b) with respect to $1'$.

\iiind Thus the oag is Archimedean with respect to $1'$.

\iind This shows that if the oag is Archimedean with respect to $1$
then it is Archimedean with respect to $1'$.

\ind This shows that the choice of $1$ element makes no difference to whether
the oag is Archimedean.

This proves the theorem. \qed }

\theorem 0.18. In any Archimedean oag with halves,

\item{(i)} $\forall x:\R\ \forall k:\N\ \exists m:\Z\
\medrat{\frac{m-1}{2^k}} < x < \medrat{\frac{m+1}{2^k}}$

\item{(ii)} $\forall x_1,\ldots x_m,y_1,\ldots y_n:\R\ (x_1,\ldots x_m <
y_1,\ldots y_n \imp \exists q:\D\ x_1,\ldots x_m < \rat q < y_1,\ldots y_n)$

\medskip\f
where $\rat\cdot$ is the monomorphism induced by the oag and any positive
element $1$.

\indentedlayout{

\proof

(i)

Consider any $x:\R$ and any $k:\N$.

\ind By choose $q,r:\D$ such that $-x < \rat q$ and $x < \rat r$.

\ind Choose integers $u \le -2^k q$ and $v \ge 2^k r$,

\ind giving $\medrat{\frac u{2^k}} \le \rat{-q} < x < \rat r \le \medrat{\frac
v{2^k}}$ and so $u < v$.

\ind Define an inductive hypothesis $P_i$ (for any $i:\Z$) as \newline
$x < \medrat{\frac i{2^k}} \imp \exists m:\Z\ \medrat{\frac{m-1}{2^k}} < x <
\medrat{\frac{m+1}{2^k}}$.

\ind Note that $P_u$ holds, since $\medrat{\frac u{2^k}} < x$.

\ind Consider any $i:\Z$ for which $P_i$ holds.

\iind Suppose $x < \medrat{\frac{i+1}{2^k}}$.

\iiind Since $\medrat{\frac{i-1}{2^k}} < \medrat{\frac i{2^k}}$ we have
$\medrat{\frac{i-1}{2^k}} < x \OR x < \medrat{\frac i{2^k}}$.

\iiind If $\medrat{\frac{i-1}{2^k}} < x$ then (taking $m$ as $i$) we have
$\exists m:\Z\ \medrat{\frac{m-1}{2^k}} < x < \medrat{\frac{m+1}{2^k}}$.

\iiind If $x < \medrat{\frac i{2^k}}$ then by $P_i$ we have $\exists m:\Z\
\medrat{\frac{m-1}{2^k}} < x < \medrat{\frac{m+1}{2^k}}$.

\iiind Thus in either case $\exists m:\Z\ \medrat{\frac{m-1}{2^k}} < x <
\medrat{\frac{m+1}{2^k}}$.

\iind This shows that $x < \medrat{\frac{i+1}{2^k}} \imp
\exists m:\Z\ \medrat{\frac{m-1}{2^k}} < x <
\medrat{\frac{m+1}{2^k}}$, i.e., $P_{i+1}$.

\ind This shows that $\forall i:\Z\ (P_i \imp P_{i+1})$.

\ind Hence by induction $\forall i\ge u\ P_i$,

\ind so $P_v$,

\ind so since $x < \medrat{\frac v{2^k}}$ this gives
$\exists m:\Z\ \medrat{\frac{m-1}{2^k}} < x < \medrat{\frac{m+1}{2^k}}$.

This shows that $\forall x:\R\ \forall k:\N\ \exists m:\Z\
\medrat{\frac{m-1}{2^k}} < x < \medrat{\frac{m+1}{2^k}}$.

\medbreak

(ii)

Consider any $x,y:\R$ such that $x < y$.

\ind Then $0 < y-x$,

\ind so choose $r:\D$ such that $0 < r$ and $\rat r < y-x$.

\ind Write $r$ as $\frac n{2^k}$, for $n:\Z^+$ and $k:\N$.

\ind By part~(i) choose $m:\Z$ such that
$\medrat{\frac{m-1}{2^{k+1}}} < x < \medrat{\frac{m+1}{2^{k+1}}}$.

\ind Then $x < \medrat{\frac{m+1}{2^{k+1}}} = \medrat{\frac{m-1}{2^{k+1}}} +
\medrat{\frac1{2^k}} < x + \medrat{\frac1{2^k}} \le x + \rat r < y$.

\ind So, taking $q = \frac{m+1}{2^{k+1}}$, we have $\exists q:\D\ x < \rat q <
y$.

This shows that $\forall x,y:\R\ (x < y \imp \exists q:\D\ x < \rat q < y)$.

Consider any $x_1,\ldots x_m,y:\R$ such that $x_1,\ldots x_m < y$.

\ind For each $i:\set{1,\ldots m}$, choose $q_i:\D$, as just shown, such that
$x_i < \rat{q_i} < y$.

\ind Choose $q$ as the maximum of $q_1,\ldots q_m$.

\ind Then $x_1,\ldots x_m < \rat q < y$.

\ind Thus $\exists q:\D\ x_1,\ldots x_m < \rat q < y$.

This shows that $\forall x_1,\ldots x_m,y\ (x_1,\ldots x_m < y \imp \exists
q:\D\ x_1,\ldots x_m < \rat q < y)$.

Consider any $x_1,\ldots x_m,y_1,\ldots y_n:\R$ such that $x_1,\ldots x_m <
y_1,\ldots y_n$.

\ind For each $j:\set{1,\ldots n}$, choose $q_j:\D$, as just shown, such that
$x_1,\ldots x_m < \rat{q_j} < y_j$.

\ind Choose $q$ as the minimum of $q_1,\ldots q_n$.

\ind Then $x_1,\ldots x_m < \rat q < y_1,\ldots y_n$.

\ind Thus $\exists q:\D\ x_1,\ldots x_m < \rat q < y_1,\ldots y_n$.

This shows that $\forall x_1,\ldots x_m,y_1,\ldots y_n\ (x_1,\ldots x_m <
y_1,\ldots y_n \imp \exists q:\D\ x_1,\ldots x_m < \rat q < y_1,\ldots y_n)$.
\qed }

\theorem 0.19. For any oags with halves $\Cal R_1$ and $\Cal R_2$, where
$\Cal R_2$ is Archimedean, and any positive elements $1_1$ of $\Cal R_1$ and
$1_2$ of $\Cal R_2$, there is at most one homomorphism $f:\Cal R_1\to\Cal R_2$
such that $f(1_1) = 1_2$.

\indentedlayout{

\skip\proof

We have $\Cal R_1\equiv\oag{_1}$ and $\Cal R_2\equiv\oag{_2}$.

Construct the induced monomorphisms $\rat\cdot_1:\Cal D\to\Cal R_1$ and
$\rat\cdot_2:\Cal D\to\Cal R_2$.

Consider any homomorphisms $f,g:\Cal R_1\to\Cal R_2$ such that
$f(1_1)=1_2=g(1_1)$.

\ind By theorem~0.16 $f \circ \rat\cdot_1 = \rat\cdot_2 = g \circ \rat\cdot_1$.

\ind Consider any $x:\R_1$.

\iind Suppose $g(x) < f(x)$.

\iiind By theorem~0.18(ii) choose $q:\D$ such that $g(x) < \rat q_2 < f(x)$.

\iiind Then $g(x) < g(\rat q_1)$ and $f(\rat q_1) < f(x)$,

\iiind so $x < \rat q_1$ and $\rat q_1 < x$,

\iiind which is a contradiction.

\iind This shows that $f(x) \le g(x)$.

\iind Similarly $g(x) \le f(x)$.

\iind So $f(x) = g(x)$.

\ind This shows that $f = g$.

This shows that there is at most one homomorphism mapping $1_1$ to $1_2$. \qed }

\subhead{0.13. Ordered division algebras}

\defn An \i{ordered division algebras} is a 10-tuple $\orf{}$, where
$\los{\R}$ is a linearly ordered set, $0,1: \R$, and $+:\R\times\R\to\R$,
$-:\R\to\R$, $\times:\R\times\R\to\R$ are functions, such that

\item{$(\alpha)$} $\forall x,y:\R\ x+y = y+x$

\item{$(\beta)$} $\forall x,y,z:\R\ x+(y+z)=(x+y)+z$

\item{$(\gamma)$} $\forall x:\R\ x+0 = x$

\item{$(\delta)$} $\forall x:\R\ x+(-x) = 0$

\item{$(\epsilon)$} $\forall x,y,z:\R\ (x+z < y+z \imp x < y)$

\item{$(\eta)$} $\forall x,y,z:\R\ (xy)z = x(yz)$

\item{$(\theta)$} $\forall x,y,z:\R\ (x+y)z = xz + yz$ and
$\forall x,y,z:\R\ z(x+y) = zx + zy$

\item{$(\iota)$} $\forall x:\R\ 1x = x = x1$

\item{$(\kappa)$} $\forall x:\R\ (x \apart 0 \imp \exists y:\R\
xy=1=yx)$

\item{$(\lambda)$} $\forall x,y,z:\R\ (xz < yz \and 0 \le z \imp x < y)$
and $\forall x,y,z:\R\ (zx < zy \and 0 \le z \imp x < y)$

\medskip\f
(where we often write $x \times y$ as $xy$). There is no assumption that
multiplication is commutative: this will be added later (and called condition
$(\zeta)$), when we define ordered fields.

\medskip\f
For any ordered division algebra $\orf{}$, $\oag{}$ is an oag, so the theorems
of \S0.10 apply.

\theorem 0.20. In any ordered division algebra $\orf{}$,

\item{(i)} $\forall x,y,z\ (x=y \imp xz=yz \and zx=zy)$

\item{(ii)} $\forall x\ 0x = 0 = x0$

\item{(iii)} $\forall x,y\ (x(-y)=-xy=(-x)y \and (-x)(-y)=xy)$

\item{(iv)} $\forall x\ (-1)x = -x = x(-1)$

\indentedlayout{

\proof For (i), prove it for $z \ge 0$ and for $z \le 0$ and apply
theorem~0.7(iv). \qed }

\defn An ordered division algebra $\orf{}$ is \i{substantial} iff $0 \apart
1$ iff $0 < 1$ iff $\exists x,y\ x \apart y$ iff $\exists x\ x \apart 0$ iff
$\exists x\ x > 0$.

\theorem 0.21. The conditions for an ordered division algebra to be
substantial are equivalent.

\indentedlayout{

\skip\proof

Consider any ordered division algebra $\orf{}$.

\ind Theorem~0.8(iii,v,xiv) give $\exists x,y\ x \apart y$ iff $\exists
x\ x \apart 0$ iff $\exists x\ x > 0$.

\ind Suppose $\exists x\ x > 0$.

\iind Choose $x > 0$.

\iind By theorem~0.20(ii) and condition~($\iota$), $0x = 0 < x = 1x$,

\iind so by condition~($\lambda$) $0 < 1$.

\ind This shows that $\exists x\ x > 0 \imp 0 < 1$.

\ind It is immediate that $0 < 1 \imp 0 \apart 1 \imp \exists x\ x \apart
0$.

This proves the theorem. \qed }

\theorem 0.22. In any ordered division algebra, $\orf{}$,

\item{} $\forall x\ (x \apart 0 \imp \exists!y\ xy=1=yx)$

\indentedlayout{

\skip\proof

Consider any $x:\R$ such that $x \apart 0$.

\ind By condition~$(\kappa)$ choose $y:\R$ such that $xy=1=yx$.

\ind Consider any $y':\R$ such that $xy'=1=y'x$.

\iind Then $y'=1y'=yxy'=y1=y$.

\ind This shows that $\forall y'\ (xy'=1=y'x \imp y'=y) $.

\ind Thus $\exists!y\ xy=1=yx$.

This shows that $\forall x\ (x \apart 0 \imp \exists!y\ xy=1=yx)$. \qed }

\defn In an ordered division algebra, $\orf{}$, for any $x:\R$ such
that $x \apart 0$, define $x\inv$ as the unique real number, given by
theorem~0.22, such that $xx\inv = 1 = x\inv x$. For any $x,y:\R$ such that $y
\apart 0$, define $x/y \equiv \frac xy \equiv xy\inv$.

\defn Define $x^2 \equiv xx$.

\theorem 0.23. In any ordered division algebra $\orf{}$,

{\parindent=35pt

\item{(i)} $\forall x:\R\ (x \apart 0 \imp (-x)\inv = -x\inv)$

\item{(ii)} $\forall x:\R\ (x > 0 \imp x\inv > 0)$

\item{(iii)} $\forall x:\R\ (x < 0 \imp x\inv < 0)$

\item{(iv)} $\forall x:\R\ (x \apart 0 \imp x\inv \apart 0)$

\item{(v)} $\forall x:\R\ (x \apart 0 \imp (x\inv)\inv = x)$

\item{(vi)} $\forall x,y,z:\R\ (z \apart 0 \imp (xy = z \iff x = zy\inv))$

\item{(vii)} $\forall x,y,z:\R\ (x \apart 0 \imp (xy = z \iff y = x\inv z))$

\item{(viii)} $1 > 0 \imp 2 > 0 \and 2\inv > 0$, where $2 \equiv 1+1$

\item{(ix)} $\forall x,y,z:\R\ (x < y \and 0 < z \imp xz < yz \and zx <
zy)$

\item{(x)} $\forall x,y,z:\R\ (x < y \and z < 0 \imp xz > yz \and zx <
zy)$

\item{(xi)} $\forall x,y,z:\R\ (x \le y \and 0 \le z \imp xz \le yz \and
zx \le zy)$

\item{(xii)} $\forall x,y,z:\R\ (x \le y \and z \le 0 \imp xz \ge yz \and
zx \ge zy)$

\item{(xiii)} $\forall x,y:\R\ (0 < x < y \imp 0 < y\inv < x\inv)$

\item{(xiv)} $\forall x,y:\R\ (0 < x \le y \imp 0 < y\inv \le x\inv)$

\item{(xv)} $\forall u,v,x,y:\R\ (-v < u < v \and -y < x < y \imp -vy <
ux < vy)$

\item{(xvi)} $\forall u,v,x,y:\R\ (-v \le u \le v \and -y \le x \le y \imp
-vy \le ux \le vy)$

\item{(xvii)} $\forall x,y:\R\ (xy > 0 \iff (x > 0 \and y > 0) \OR (x < 0
\and y < 0))$

\item{(xviii)} $\forall x,y:\R\ (xy < 0 \iff (x > 0 \and y < 0) \OR (x < 0
\and y > 0))$

\item{(xix)} $\forall x,y:\R\ (xy \apart 0 \iff x,y \apart 0)$

\item{(xx)} $\forall x,y,z:\R\ (xz \apart yz \iff x \apart y \and z \apart
0)$ and $\forall x,y,z:\R\ (zx \apart zy \iff x \apart y \and z \apart 0)$

\item{(xxi)} $\forall x,x',y,y':\R\ (xy \apart x'y' \imp x \apart x' \OR y
\apart y')$

\item{(xxii)} $\forall x:\R\ (x^2 > 0 \iff x \apart 0)$

\item{(xxiii)} $\forall x:\R\ (x = 0 \iff x^2 = 0)$

\item{(xxiv)} $\forall x:\R\ x^2 \ge 0$

\item{(xxv)} $\forall x,y\ge0\ (x < y \iff x^2 < y^2)$ and $\forall x,y\le0\ (y
< x \iff x^2 < y^2)$

\item{(xxvi)} $\forall x:\R\ \forall y\ge0\ (x^2 < y^2 \iff (x < y \and -x <
y) \iff -y < x < y)$

\item{(xxvii)} $\forall x:\R\ \forall y\ge0\ (x^2 \le y^2 \iff
(x \le y \and -x \le y) \iff -y \le x \le y)$

\item{(xxviii)} $\forall x,y:\R\ (x^2 \apart y^2 \iff x \apart y \and x \apart
-y)$

\item{(xxix)} $\forall x,y:\R\ (x \apart 0 \and x^2 = y^2 \imp x = y \OR x =
-y)$

\item{(xxx)} $\forall x,y\apart0\ (x \apart y \iff x\inv \apart y\inv)$

\item{(xxxi)} $\forall x,y\apart 0\ (xy \apart 0 \and (xy)\inv = y\inv
x\inv)$

\item{(xxxii)} $0 \apart 1 \imp \forall x,y:\R\ (xy \apart 1 \imp yx \apart 1)$

\item{(xxxiii)} $\forall x,y:\R\ (x+y \apart 0 \imp x(x+y)\inv y =
y(x+y)\inv x)$

}

\indentedlayout{

\proof I shall prove only the last two parts.

(xxxii)

Suppose $0 \apart 1$ and consider any $x,y:\R$ such that $xy \apart 1$.

\ind Then $0 \apart yx \OR yx \apart 1$.

\ind Suppose $0 \apart yx$.

\iind Then by part~(xix) $y \apart 0$,

\iind so by part~(iv) $y\inv \apart 0$,

\iind so since $xy \apart 1$ part~(xx) gives $x = x1 = xyy\inv \apart
y\inv$ and so $yx \apart yy\inv = 1$.

\ind This shows that $0 \apart yx \imp yx \apart 1$.

\ind Thus in both cases $yx \apart 1$.

This shows that $0 \apart 1 \imp \forall x,y\ (xy \apart 1 \imp yx \apart 1)$.

\medbreak

(xxxiii)

Consider any $x,y:\R$ such that $x+y \apart 0$.

\ind Then $x(x+y)\inv x + x(x+y)\inv y = x(x+y)\inv (x+y) = x
= (x+y) (x+y)\inv x = x (x+y)\inv x + y (x+y)\inv x$,

\ind so by theorem~0.8(iv) $x(x+y)\inv y = y (x+y)\inv x$.

This shows that $\forall x,y\ (x+y \apart 0 \imp x(x+y)\inv y = y(x+y)\inv x)$.
\qed }

\theorem 0.24. In any ordered division algebra $\orf{}$,

\item{} $\forall a,b,c,d,e,f\ (a,d \apart 0
\and b a\inv c d\inv \apart 1 \imp \exists!x,y\ (xa+yb=e \and xc+yd=f))$.

\indentedlayout{

\proof

Consider any $a,b,c,d,e,f:\R$ such that $a,d \apart 0$ and $b a\inv c d\inv
\apart 1$.

\ind By theorem~0.23(xxxii) $c d\inv b a\inv \apart 1$,

\ind so $ b a\inv c \apart d$ and $c d\inv b \apart a$.

\ind Consider any $x,y:\R$.

\iind Suppose $x = (e - fd\inv b)(a - c d\inv b)\inv$ and $y = (f - ea\inv c)(d
- ba\inv c)\inv$.

\iiind Suppose $b = 0$.

\iiiind Then $x = ea\inv$,

\iiiind so $xa+yb = e$.

\iiind This shows that $b = 0 \imp xa+yb = e$.

\iiind Suppose $b \apart 0$.

\iiiind Then
$$\hskip-15pt\eqalign{
xa+yb
&=(e - fd\inv b)(a - c d\inv b)\inv a + (f - ea\inv c)(d
- ba\inv c)\inv b \cr
&= (e - fd\inv b)b\inv d(ab\inv d - c)\inv a +
(f - ea\inv c)(ab\inv d - c)\inv a \cr
&= (eb\inv d - f + f - ea\inv c) (ab\inv d - c)\inv a \cr
&= ea\inv(ab\inv d - c) (ab\inv d - c)\inv a \cr
&= e.
}$$

\iiind This shows that $b \apart 0 \imp xa+yb =e$.

\iiind Hence by theorem~0.1 $xa+yb = e$.

\iiind Similarly $xc+yd = f$.

\iind This shows that $x = (e - fd\inv b)(a - c d\inv b)\inv \and y = (f -
ea\inv c)(d - ba\inv c)\inv \imp xa+yb = e \and xc+yd = f$.

\iind Conversely suppose $xa+yb = e$ and $xc+yd = f$.

\iiind From the first hypothesis $xc + yba\inv c = ea\inv c$,

\iiind so, subtracting this from the second hypothesis, $y(d-ba\inv c) =
f-ea\inv c$,

\iiind so $y = (f-ea\inv c)(d-ba\inv c)\inv$.

\iiind Similarly $x = (e-fd\inv b)(a-cd\inv b)\inv$.

\iind This shows that $xa+yb = e \and xc+yd = f \imp
x = (e-fd\inv b)(a-cd\inv b)\inv \and y = (f-ea\inv c)(d-ba\inv c)\inv$.

\ind This shows that $\exists!x,y\ (xa+yb=e \and xc+yd=f)$.

This shows that $\forall a,b,c,d,e,f\ (a,d \apart 0 \and b a\inv c d\inv \apart
1 \imp \exists!x,y\ (xa+yb=e \and xc+yd=f))$. \qed }

\theorem 0.25. For any substantial ordered division algebra $\orf{}$, the oag
$\oag{}$ has halves. Moreover, the division notation $\frac x2 \equiv x 2\inv$
agrees with the halving notation $\frac x2$ introduced in theorem~0.10.

\indentedlayout{

\proof

Consider any substantial ordered division algebra $\orf{}$.

\ind Theorem~0.23(viii) gives us $2 > 0$, so $2\inv$ exists.

\ind Consider any $x:\R$.

\iind Then $x 2\inv + x 2\inv = x 2\inv (1+1) = x 2\inv 2 = x1 = x$,

\iind so $\exists y:\R\ y+y=x$.

\ind This shows that $\forall x:\R\ x 2\inv + x 2\inv = x$ and the oag has
halves.

This proves the theorem. \qed }

\subhead{0.14. Square roots}
In this section consider an arbitrary ordered division algebra $\Cal R \equiv
\orf{}$.

\defn $\Cal R$ \i{has positive square roots} (or is \i{Euclidean}) iff it satisfies
$\forall x\g0\ \exists y\g0\ y^2 = x$.

\medskip\f
We write $\sqrt x = y$, where there is a $y > 0$ such that $x = y^2$ ($y$ is
unique by theorem~0.23(xxv)).

\defn $\Cal R$ is \i{Pythagorean} iff it satisfies
$\forall x\!\apart\!0\ \forall y\ \exists z\ z^2 = x^2+y^2$.

\medskip\f
If $\Cal R$ has positive square roots then it is Pythagorean.

\theorem 0.26. If $\Cal R$ is Pythagorean then
$$ \forall(x_1,\ldots x_n)\!\apart\!(0,\ldots 0)\ \exists!y\g0\ y^2 =
\sum_{i=1}^n x_i^2 $$
(where $(x_1,\ldots x_n)\apart(0,\ldots 0)$ means $\exists i:\set{1,\ldots n}\
x_i \apart 0$).

\indentedlayout{

\skip\proof

Suppose $\Cal R$ is Pythagorean.

\ind Consider any $n$-tuple $(x_1,\ldots x_n) \apart (0,\ldots 0)$.

\iind Choose $i:\set{1,\ldots n}$ such that $x_i \apart 0$.

\iind Renumber the remaining terms $x_1,\ldots ,\widehat{x_i}, \ldots x_n$ as
$z_1,\ldots z_{n-1}$.

\iind For any $j:\set{0,\ldots n-1}$, define the inductive hypothesis $P_j$ as
$\exists y\g0\ y^2 = x_i^2 + z_1^2 + \cdots + z_j^2$.

\iind Then $P_0$ holds: if $x_i > 0$ choose $y \equiv x_i$, and if $x_i < 0$
choose $y \equiv -x_i$.

\iind Consider any $j:\set{0,\ldots n-2}$ such that $P_j$ holds.

\iiind Then choose $u\g0$ such that $u^2 = x_i^2 + z_1^2 + \cdots + z_j^2$.

\iiind Since $\orf{}$ is Pythagorean, choose $v$ such that $v^2 = u^2 +
x_{j+1}^2$.

\iiind By theorem~0.23(xxii,xxiv) $u^2 > 0$ and $x_{j+1}^2 \ge 0$,

\iiind so by theorem~0.8(viii) $v^2 > 0$,

\iiind so by theorem~0.23(xxii) $v \apart 0$.

\iiind Choose $y \equiv v$ if $v > 0$, and $y \equiv -v$ if $v < 0$;

\iiind then $y > 0$ and $y^2 = v^2 = u^2 + x_{j+1}^2 =
x_i^2 + z_1^2 + \cdots + z_{j+1}^2$,

\iiind thus proving $P_{j+1}$.

\iind This shows that $\forall j:\{0,\ldots n-2\}\ (P_j \imp P_{j+1})$.

\iind Hence by induction $P_{n-1}$ holds,
i.e., $\exists y\g0\ y^2 = x_i^2 + z_1^2 + \cdots + z_{n-1}^2 = \sum_{j=1}^n
x_j^2$.

\iind For uniqueness, consider any $y,y'\g0$ such that $y^2, y'^2 =
\sum_{i=1}^n x_i^2$.

\iiind By the contrapositive of theorem~0.23(xxv), $y=y'$.

\iind This shows that $\exists^{\le1} y\g0\ y^2 = \sum_{i=1}^n x_i^2$.

\iind Thus $\exists!y\g0\ y^2 = \sum_{i=1}^n x_i^2$.

\ind This shows that $\forall(x_1,\ldots x_n)\!\apart\!(0,\ldots 0)\
\exists!y\g0\ y^2 = \sum_{i=1}^n x_i^2$.

This proves the theorem. \qed }

\medskip\f
The unique $y$ in this theorem is called $\sqrt{\sum_{i=1}^n x_i^2}$.

\subhead{0.15. Ordered fields}

\defn An \i{ordered field} is an ordered division algebra $\orf{}$ satisfying
the additional condition

\item{$(\zeta)$} $\forall x,y:\R\ xy = yx$

\medskip\f
Since an ordered field is an ordered division algebra and contains an ordered
abelian group the theorems of \S0.10 and \S0.13 apply.

\defn The \i{ordered field of rational numbers} is $\Cal Q \equiv
(\Q,=,\apart,<,\le,0,1,+,-,\allowbreak\times)$, where $\Q$ is the class of
rational numbers and $=,\apart,<,\le,0,1,+,-,\times$ are defined as usual on
rational numbers.

\defn A \i{substantial} ordered field is defined as for division
algebras.

\defn The \i{inverse} $x\inv$ and \i{square} $x^2$ of an element $x:\R$ are
defined as for division algebras.

\subhead{0.16. Homomorphisms of ordered division algebras (and fields)}

\defn A \i{homomorphism} $f:\orf{_1}\to\orf{_2}$, where $\orf{_1}$ and
$\orf{_2}$ are ordered division algebras, is a function $f:\R_1\to\R_2$ such
that

\item{(a)} $\forall x,y:\R_1\ (f(x) <_2 f(y) \imp x <_1 y)$

\item{(b)} $\forall x,y:\R_1\ f(x+_1y) =_2 f(x) +_2 f(y)$

\item{(c)} $\forall x,y:\R_1\ f(x \times_1 y) =_2 f(x) \times_2 f(y)$.

\medskip\f
For any ordered division algebra $\Cal R\equiv \orf{}$, the \i{identity
homomorphism} $id_{\Cal R}:\Cal R\to\Cal R$ is the identity function on $\R$.

\defn A \i{monomorphism} of ordered division algebras is a positively
injective homomorphism.

\theorem 0.27. A function $f:\R_1\to\R_2$ is a monomorphism iff it satisfies
the conditions

\item{(a)} $\forall x,y:\R_1\ (f(x) <_2 f(y) \iff x <_1 y)$

\item{(b)} $\forall x,y:\R_1\ f(x+_1y) =_2 f(x) +_2 f(y)$

\item{(c)} $\forall x,y:\R_1\ f(x \times_1 y) =_2 f(x) \times_2 f(y)$.

\indentedlayout{

\skip\proof

Consider any function $f:\R_1\to\R_2$, where $\orf{_1}$ and $\orf{_2}$ are
ordered division algebras. (I shall drop the subscripts on the relation
symbols.)

\ind Suppose $f$ is a monomorphism.

\iind Consider any $x,y:\R_1$ such that $x < y$.

\iiind Then $x \apart y$, so $f(x) \apart f(y)$,

\iiind so $f(x) < f(y) \OR f(y) < f(x)$.

\iiind If $f(y) < f(x)$ then $y < x$, which is not so.

\iiind So in fact $f(x) < f(y)$.

\iind This shows that $\forall x,y:\R_1\ (x < y \imp f(x) < f(y))$.

\iind This, together with the conditions~(a,b,c) for a homomorphism, gives
conditions~(a,b,c) of this theorem.

\ind This shows that any monomorphism satisfies conditions~(a,b,c).

\ind Conversely, if $f$ satisfies conditions~(a,b,c) of this theorem then it is
a homomorphism and is positively injective, and so is a monomorphism.

This proves the theorem. \qed }

\theorem 0.28. For any homomorphism $f:\Cal R_2\to\Cal R_2$ of ordered
division algebras $\Cal R_1\equiv\orf{_1}$ and $\Cal R_2\equiv\orf{_2}$, the
following conditions are equivalent:

\item{(a)} $\exists x:\R_1\ f(x) \apart_2 0_2$

\item{(b)} $\Cal R_2$ is substantial and $f(1_1) =_2 1_2$

\item{(c)} $\Cal R_1$ is substantial and $f$ is a monomorphism.

\indentedlayout{

\skip\proof (I shall drop the subscripts on the relation and function symbols.)

Since $f$ is an oag homomorphism theorem~0.11(i) gives $f(0_1) = 0_2$.

Assume condition~(a).

\ind Choose $x:\R_1$ such that $f(x) \apart 0_2$.

\ind Then $\Cal R_2$ is substantial.

\ind Also $1_1 x = x$,

\ind so $f(1_1) f(x) = f(x)$,

\ind so $f(1_1) = f(1_1) f(x) f(x)\inv = f(x) f(x)\inv = 1_2$.

This shows that condition~(a) implies condition~(b).

Assume condition~(b).

\ind Then $f(1_1) = 1_2 > 0_2 = f(0_1)$,

\ind so $1_1 > 0_1$, i.e., $\Cal R_1$ is substantial.

\ind Consider any $x,y:\R_1$ such that $x < y$.

\iind Then $0 < y - x$,

\iind so choose $z:\R_1$ such that $(y-x)z = 1_1$.

\iind Suppose $z < 0_1$.

\iiind Then $0_1 < -z$ and $y(-z) = x(-z) - 1_1 < x(-z)$,

\iiind so by condition~($\lambda$) $y < x$,

\iiind contrary to hypothesis.

\iind This shows that $z \ge 0_1$,

\iind so $f(z) \ge f(0_1) = 0_2$.

\iind Also $(f(y)-f(x))f(z) = f(1_1) = 1_2 > 0_2$,

\iind so $f(x)f(z) < f(y)f(z)$,

\iind so by condition~($\lambda$) $f(x) < f(y)$.

\ind This shows that $\forall x,y:\R_1\ (x < y \imp f(x) < f(y))$.

\ind Thus by theorem~0.27 $f$ is a monomorphism.

This shows that condition~(b) implies condition~(c).

Assume condition~(c).

\ind Then $0_1 < 1_1$,

\ind so $0_2 = f(0_1) < f(1_1)$,

\ind so $\exists x:\R_1\ f(x) \apart 0_2$.

This shows that condition~(c) implies condition~(a).

Hence all three conditions are equivalent. \qed }

\theorem 0.29. If $f:\orf{_1}\to\orf{_2}$ is a homomorphism between ordered
division algebras then

\item{(i)} $f(0_1) =_2 0_2$

\item{(ii)} $\forall x:\R_1\ f((-_1)x) =_2 (-_2) f(x)$

\item{(iii)} $f$ respects apartness

\item{(iv)} $\forall x:\R_1\ (f(x) \apart_2 0_2 \imp f(x\inv) =_2
f(x)\inv)$.

\indentedlayout{

\skip\proof

(i,ii,iii) follow from theorem~0.11, since $f$ is also an oag homomorphism.

\medbreak

(iv) (I drop the subscripts on the relation and function symbols.)

Consider any $x:\R_1$ such that $f(x) \apart 0_2$.

\ind By theorem~0.28 $f(1_1) = 1_2$,

\ind and $f(x) \apart 0_2 = f(0_1)$,

\ind so $x \apart 0_1$,

\ind so $f(x\inv) = 1_2 f(x\inv) = f(x)\inv f(x)f(x\inv) = f(x)\inv f(xx\inv)
= f(x)\inv f(1_1) = f(x)\inv 1_2 = f(x)\inv$.

This shows that $\forall x:\R_1\ (f(x) \apart 0_2 \imp f(x\inv) = f(x)\inv)$.
\qed }

\defn An \i{isomorphism} between ordered division algebras is a positively
bijective homomorphism, or equivalently a homomorphism with an inverse function
that is also a homomorphism.

\medskip\f
We write $\Cal R_1 \iso \Cal R_2$ iff there exists an isomorphism $f:\Cal R_1
\to \Cal R_2$.

Since all ordered fields are ordered division algebras the definitions of
homomorphism, monomorphism and isomorphism apply to them too.

\theorem 0.30.

\item{(i)} If $f:\Cal R_2\to \Cal R_3$ and $g:\Cal R_1\to\Cal R_2$ are
homomorphisms then $f \circ g:\Cal R_1\to\Cal R_3$ is a homomorphism.

\item{(ii)} If $f:\Cal R_2\to \Cal R_3$ and $g:\Cal R_1\to\Cal R_2$ are
monomorphisms then $f \circ g:\Cal R_1\to\Cal R_3$ is a monomorphism.

\item{(iii)} If $f:\Cal R_2\to \Cal R_1$ is a monomorphism and
$g:\Cal R_1\to\Cal R_2$ is a homomorphism, and $f \circ g = id_{\Cal R_1}$, then
$g \circ f = id_{\Cal R_2}$.

\item{(iv)} If $f$ is an isomorphism then its inverse function is unique and is
also an isomorphism.

\indentedlayout{

\skip\proof

(i) and (ii) are immediate.

\medbreak

(iii) follows from theorem~0.13(ii).

\medbreak

(iv)

Consider any isomorphism $f:\Cal R_1\to\Cal R_2$.

\ind Then it has an inverse homomorphism $f\inv:\Cal R_2\to\Cal R_1$.

\ind By theorem~0.13(iii) $f\inv$ is the only inverse function.

\ind But $f$ is the inverse function of $f\inv$, so $f\inv$ is also an
isomorphism.

This proves part~(iv). \qed }

\theorem 0.31. For any substantial ordered division algebra $\Cal R$ there
exists a unique monomorphism $\rat\cdot:\Cal Q\to\Cal R$.

\indentedlayout{

\def\irat#1{[#1]_0}

\proof

We have $\Cal Q \equiv (\Q,=,\apart,<,\le,0,1,+,-,\times)$ and $\Cal R \equiv
\orf{}$.

Define a function $\irat\cdot:\N\to\R$ recursively by $\irat 0 = 0$ and $\forall
n:\N\ \irat{n+1} \equiv \irat n + 1$.

Extend $\irat\cdot$ to a function $\Z\to\R$ by $\forall n:\Z^+\ \irat{-n} \equiv
-\irat n$.

Define a function $\rat\cdot:\Q\to\R$ by $\forall m:\Z\ \forall n:\Z^+\
\medrat{\frac mn} \equiv \irat m (\irat n)\inv$.

Then $\rat\cdot$ is the unique monomorphism. \qed }

\medskip\f
The monomorphism $\rat\cdot:\Cal Q\to\Cal R$ is said to be \i{induced} by the
substantial ordered division algebra $\Cal R \equiv \orf{}$.

\theorem 0.32. If $f:\Cal R_1 \to \Cal R_2$ is a monomorphism of substantial
ordered division algebras $\Cal R_1,\Cal R_2$, with induced monomorphisms
$\rat\cdot_1:\Cal Q\to\Cal R_1$ and $\rat\cdot_2:\Cal Q\to\Cal R_2$, then $f
\circ \rat\cdot_1 = \rat\cdot_2$.

\indentedlayout{

\proof

By theorem~0.30(ii) $f \circ \rat\cdot_1: \Cal Q\to\Cal R_2$ is a monomorphism,

so by the uniqueness part of theorem~0.31 $f \circ \rat\cdot_1 = \rat\cdot_2$.
\qed }

\theorem 0.33. For any substantial ordered division algebra $\orf{}$,
inducing a monomorphism $\rat\cdot:\Cal Q\to\orf{}$, the restriction of
$\rat\cdot$ to $\D$ is the oag monomorphism $\rat\cdot:\Cal D\to\oag{}$ induced
by the oag $\oag{}$ and $1$.

\indentedlayout{

\proof

Since $\rat\cdot$ is an ordered division algebra monomorphism, the restriction
$\rat\cdot|_\D:\Cal D\to\oag{}$ is an oag monomorphism,

and $\rat\cdot|_\D(1) \equiv \rat 1 = 1$,

so by theorem~0.15 $\rat\cdot|_\D$ is the oag monomorphism induced by $\oag{}$
and $1$. \qed }

\subhead{0.17. Archimedean ordered division algebras (and fields)}

\defn An ordered division algebra $\orf{}$ is \i{Archimedean} iff it is
substantial and it satisfies either of the two equivalent conditions

\item{(a)} $\forall q:\Q\ \forall x:\R\ (\rat q < x \imp \exists r:\Q\ (q < r
\and \rat r < x))$,

\item{(b)} $\forall x:\R\ \exists q:\Q\ x < \rat q$.

\medskip\f
This definition applies to ordered fields too.

\theorem 0.34. For any substantial ordered division algebra $\orf{}$,

\item{(i)} the Archimedean conditions (a) and (b) are equivalent, as claimed;

\item{(ii)} $\orf{}$ is Archimedean iff the oag with halves $\oag{}$ is.

\indentedlayout{

\proof

(i)

Assume condition~(a).

\ind Consider any $x:\R$.

\iind By theorem~0.9(i) choose $y:\R$ such that $\rat 1, x < y$.

\iind Then $\rat 0 < \rat 1 < y$,

\iind so by theorem~0.23(ii) $\rat 0 < y\inv$,

\iind so by condition~(a) choose $r:\Q^+$ such that $\rat r < y\inv$.

\iind Thus $\rat 0 < \rat r < y\inv$,

\iind so by theorem~0.23(xiii) $\rat 0 < y < \rat r\inv$,

\iind so $x < y < \rat r\inv = \rat{r\inv}$,

\iind so $\exists q:\Q\ x < \rat q$.

\ind This shows that $\forall x:\R\ \exists q:\Q\ x < \rat q$, i.e.,
condition~(b).

This shows that (a)$\imp$(b).

\smallbreak

Assume condition~(b).

\ind Consider any $q:\Q$ and any $x:\R$ such that $\rat q < x$.

\iind Then $0 < x-\rat q$,

\iind so $(x-\rat q)\inv$ exists and by theorem~0.23(ii) $0 < (x-\rat q)\inv$.

\iind By condition~(b) choose $s:\Q$ such that $(x-\rat q)\inv < \rat s$.

\iind Then $0 < \rat s$, so $0 < s$ and $0 < s\inv$ and $q + s\inv > q$.

\iind By theorem~0.23(xiii,v) $0 < \rat s\inv < x-\rat q$,

\iind so $\rat{q+s\inv} = \rat q+\rat s\inv < x$.

\iind Thus $\exists r:\Q\ (q < r \and \rat r < x)$.

\ind This shows that $\forall q:\Q\ \forall x:\R\ (\rat q < x \imp
\exists r:\Q\ (q < r \and \rat r < x))$, i.e., condition~(a).

This shows that (b)$\imp$(a).

\medbreak

(ii)

By theorem~0.33 the induced oag monomorphism is the restriction to $\D$ of the
induced ordered division algebra monomorphism.

Suppose the ordered division algebra $\orf{}$ is Archimedean.

\ind Then the two conditions
$\forall q:\Q\ \forall x:\R\ (\rat q < x \imp \exists r:\Q\ (q < r \and \rat r <
x))$ and $\forall x:\R\ \exists q:\Q\ x < \rat q$ hold.

\ind Consider any $q:\D$ and any $x:\R$ such that $\rat q < x$.

\iind Choose $r:\Q$ such that $q < r$ and $\rat r < x$.

\iind Choose a natural number $k$ such that $\frac1{2^k} < r-q$.

\iind Choose the integer $n = \floor{2^kr}$, i.e., $2^kr$ rounded down to an
integer.

\iind Then $n \le 2^kr < n+1$,

\iind so $2^kq < 2^kr - 1 < n \le 2^kr$,

\iind so $q < \frac n{2^k} \le r$,

\iind so $\medrat{\frac n{2^k}} \le \rat r < x$.

\iind Thus $\exists u:\D\ (q < u \and \rat u < x)$.

\ind This shows that $\forall q:\D\ \forall x:\R\ (\rat q < x \imp
\exists u:\D\ (q < u \and \rat u < x))$.

\ind Consider any $x:\R$.

\iind Choose rational $q$ such that $x < \rat q$.

\iind Choose an integer $n > q$.

\iind Then $x < \rat q < \rat n$,

\iind so $\exists r:\D\ x < \rat r$.

\ind This shows that $\forall x:\R\ \exists r:\D\ x < \rat r$.

\ind This verifies both conditions for the oag $\oag{}$ to be Archimedean.

This shows that if the ordered division algebra is Archimedean then so is the
oag.

Conversely suppose the oag is Archimedean.

\ind Then $\forall x:\R\ \exists q:\D\ x < \rat q$,

\ind so $\forall x:\R\ \exists q:\Q\ x < \rat q$,

\ind so the ordered division algebra is Archimedean.

This shows that if the oag is Archimedean then so is the ordered division
algebra. \qed }

\theorem 0.35. In any Archimedean ordered division algebra $\Cal R \equiv
\orf{}$,

\item{(i)} $\forall x:\R\ \exists q:\Q\ \rat q < x$

\item{(ii)} $\forall x:\R\ \forall n:\Z^+\ \exists m:\Z\
\medrat{\frac{m-1}n} < x < \medrat{\frac{m+1}n}$

\item{(iii)} $\forall x_1,\ldots x_m,y_1,\ldots y_n:\R\ (x_1,\ldots x_m <
y_1,\ldots y_n \imp \exists q:\Q\ x_1,\ldots x_m < \rat q < y_1,\ldots y_n)$

\item{(iv)} $\forall x,y:\R\ (\forall q:\Q\ (\rat q < x \imp \rat q < y) \imp x
\le y)$

\item{(v)} $\forall x,y:\R\ (\forall q:\Q\ (y < \rat q \imp x < \rat q) \imp x
\le y)$.

\indentedlayout{

\proof

By theorem~0.34(ii) the oag $\oag{}$ is Archimedean, so we may use
theorem~0.18.

(i)

Consider any $x:\R$.

\ind By Archimedean condition~(b) choose rational $r$ such that $-x < \rat r$.

\ind Then $\rat{-r} = -\rat r < x$,

\ind so $\exists q:\Q\ \rat q < x$.

This shows that $\forall x:\R\ \exists q:\Q\ \rat q < x$.

\medbreak

(ii)

Consider any $x:\R$ and any $n:\Z^+$.

\ind Choose $k:\N$ such that $2^k > 2n$.

\ind By theorem~0.18(i) choose $M:\Z$ such that
$\medrat{\frac{M-1}{2^k}} < x < \medrat{\frac{M+1}{2^k}}$.

\ind Choose the integer $m \equiv \medfloor{\frac{(M-1)n}{2^k}+1}$, where
$\floor\cdot$ rounds down to the nearest integer.

\ind Then $\frac{m-1}n \le \frac{M-1}{2^k} < \frac mn$.

\ind Then $\medrat{\frac{m-1}n} \le \medrat{\frac{M-1}{2^k}} < x
< \medrat{\frac{M+1}{2^k}} < \medrat{\frac mn + \frac2{2^k}} < \medrat{\frac mn
+ \frac2{2n}} = \medrat{\frac{m+1}n}$.

\ind Thus $\exists m:\Z\ \medrat{\frac{m-1}n} < x < \medrat{\frac{m+1}n}$.

This shows that $\forall x:\R\ \forall n:\Z^+\ \exists m:\Z\
\medrat{\frac{m-1}n} < x < \medrat{\frac{m+1}n}$.

\medbreak

(iii)

Consider any $x_1,\ldots x_m,y_1,\ldots y_n:\R$ such that $x_1,\ldots x_m <
y_1,\ldots y_n$.

\ind By theorem~0.18(ii) $\exists q:\D\ x_1,\ldots x_m < \rat q <
y_1,\ldots y_n$,

\ind so $\exists q:\Q\ x_1,\ldots x_m < \rat q <
y_1,\ldots y_n$.

This shows that $\forall x_1,\ldots x_m,y_1,\ldots y_n:\R\ \exists q:\Q\
x_1,\ldots x_m < \rat q < y_1,\ldots y_n$.

\medbreak

(iv,v) follow immediately from (iii). \qed }

\theorem 0.36. Any Archimedean ordered division algebra is an ordered field.

\indentedlayout{

\proof

Consider any Archimedean ordered division algebra $\orf{}$.

\ind We must show that multiplication is commutative.

\ind Construct the induced monomorphism $\rat\cdot:\Cal Q \to \orf{}$.

\ind Now we show $\forall x:\R\ \forall n:\Z\ \rat n x = x \rat n$,

\ind then we infer $\forall x:\R\ \forall q:\Q\ \rat q x = x \rat
q$,

\ind then $\forall x,y:\R\ xy = yx$ (prove it for $y > 0$ and for $y < 0$
and for $y = 0$ and apply theorem~0.7(i)).

\ind Thus $\orf{}$ is an ordered field.

This shows that any Archimedean ordered division algebra is an ordered field.
\qed }

\subhead{0.18. Subfields}

\defn An ordered field, $\Cal R_1\equiv\orf{_1}$, is a \i{subfield} of
another one, $\Cal R_2\equiv\orf{_2}$, iff $\R_1 \subseteq \R_2$ and $0_1 = 0_2$
and $1_1 = 1_2$ and $=_1,\apart_1,<_1,\le_1,+_1,-_1,\times_1$ are the
restrictions of $=_2,\apart_2,<_2,\le_2,$ $+_2,-_2,\times_2 $ to $\R_1$.

\theorem 0.37. If $\Cal R_1$ is a subfield of $\Cal R_2$ then the inclusion
function $i:\Cal R_1\to\Cal R_2$ is a monomorphism.

\indentedlayout{

\skip\proof This is immediate. \qed }

\defn If $f:\Cal R_1\to\Cal R_2$ is a homomorphism of ordered fields $\Cal
R_1\equiv\orf{_1}$ and $\Cal R_2\equiv\orf{_2}$ then the \i{image} $f(\Cal R_1)$
is $(f(\R_1),=',\apart',<',\le',0_2,1_2,+',-',\times')$, where
$=',\apart',<',\le',+',-',\times'$ are the restrictions of
$=_2,\apart_2,<_2,\le_2,+_2,-_2,\times_2$ to $f(\R_1)$.

\theorem 0.38. If $f:\Cal R_1\to\Cal R_2$ is a monomorphism of ordered fields
then $f(\Cal R_1)$ is an ordered field and a subfield of $\Cal R_2$.

\indentedlayout{

\skip\proof

Consider any monomorphism $f:\Cal R_1\to\Cal R_2$.

\ind Then $f(\Cal R_1)$ is isomorphic to $\Cal R_1$ and so satisfies the axioms
for an ordered field.

\ind It is immediate that $f(\Cal R_1)$ is a subfield of $\Cal R_2$.

This proves the theorem. \qed }

\defn A subfield $\Cal R_1 \equiv \orf{_1}$ of $\Cal R_2 \equiv \orf{_2}$ is
\i{full} iff $\forall x,y:\R_2\ (x:\R_1 \and x = y \imp y:\R_1)$.

\medskip\f
Similar definitions and theorems apply to ordered division algebras and ordered
abelian groups.

\subhead{0.19. Real numbers}
Of the many equivalent ways of defining real numbers I shall give two.

\defn A \i{Cauchy real} is a function $x:\N\to\Q$ such that
$$ \forall\epsilon:\Q^+\, \exists N\ \forall m,n \!>\! N\ |x_m-x_n| <
\epsilon.
$$

\defn Define the relations $<,\le,\apart,=$ on Cauchy reals by
$$\eqalign{
x < y \ &\iff\
\exists \epsilon:\Q^+\, \exists N\ \forall n \!>\! N\ x_n < y_n - \epsilon
\cr
x \le y \ &\iff\
\forall \epsilon:\Q^+\, \exists N\ \forall n \!>\! N\ x_n < y_n + \epsilon
\cr
x \apart y \ &\iff\
\exists \epsilon:\Q^+\, \exists N\ \forall n \!>\! N\ |x_n - y_n| > \epsilon
\cr
x = y \ &\iff\
\forall\epsilon:\Q^+\, \exists N \ \forall n \!>\! N\ |x_n-y_n| < \epsilon.
\cr
}$$

\bigbreak\f
The second definition uses Dedekind cuts.

\defn A \i{Dedekind real} is a pair of sets $(A,B)$ such that

\blob $A$ and $B$ are inhabited sets of rationals,

\blob $\forall q:A\ \exists r \!>\! q \ r : A$,

\blob $\forall q:B\ \exists r \!<\! q \ r : B$,

\blob $A \cap B = \emptyset$,

\blob $\forall q,r:\Q\ (q < r \imp q : A \OR r : B)$.

\medskip\f
(Thus for example $(\Q^-,\Q^+)$ is a Dedekind real; $(\Q^-,\Q^{\ge0})$ and
$(\Q^{\le0},\Q^+)$ are not.)

\defn Define the relations $<,\le,\apart,=$ on Dedekind reals by
$$\eqalign{
(A,B) < (C,D) \ &\iff\ \exists q:\Q\ q : B \cap C \cr
(A,B) \le (C,D) \ &\iff\ A \subseteq C \ \iff\ D \subseteq B \ \iff\ A \cap D =
\emptyset \cr
(A,B) \apart (C,D) \ &\iff\ \exists q:\Q\ q : (B \cap C) \cup (A \cap D) \cr
(A,B) = (C,D) \ &\iff\ A = C \ \iff \ B = D. \cr
}$$

\medbreak\f
Maximum and minimum functions are defined on Dedekind reals by
$$\eqalign{
\max((A,B),(C,D)) &\equiv (A \cup C, B \cap D) \cr
\min((A,B),(C,D)) &\equiv (A \cap C, B \cup D).
}$$
(Note that a general ordered field need not have a maximum or a minimum
function.) Addition, subtraction and multiplication functions can be defined on
Cauchy reals and Dedekind reals to form ordered fields. There is an isomorphism
between Cauchy reals and Dedekind reals: a Cauchy real $x$ corresponds to a
Dedekind real $(A,B)$, where
$$\eqalign{
A &= \comp{q:\Q}{\exists\epsilon:\Q^+\ \exists N\ \forall n\g N\ q < x_n -
\epsilon} \cr
B &= \comp{q:\Q}{\exists\epsilon:\Q^+\ \exists N\ \forall n\g N\ q > x_n +
\epsilon}
}$$
This gives us a single ordered field $\Cal R\equiv\orf{}$ of real numbers. It
has positive square roots and so is Pythagorean.

The induced monomorphism $\rat\cdot:\Cal Q \to \Cal R$ can be defined by
$$ \forall q:\Q\ \forall n\ \rat q_n = q $$
on Cauchy reals and
$$ \forall q:\Q\ \rat q \equiv (\comp{r}{r < q},\comp{r}{r > q}) $$
on Dedekind reals. Then $\Cal R$ is Archimedean.

\subhead{0.20. Completeness}
There are several concepts of completeness. We shall just need three of them. We
shall define them for an ordered abelian group (oag) with halves $\oag{}$ and
for an ordered field $\orf{}$. (They could be defined for ordered division
algebras too.)

\defn A \i{Cauchy sequence} is a sequence $a$ in $\R$ such that
$$ \forall\epsilon:\R^+\, \exists N\ \forall m,n\g N\ \ a_m-a_n < \epsilon.
$$
(We shall take all sequences in $\R$ to be defined on $\Z^+$, rather than on
$\N$. The variables $N,m,n$ range over $\Z^+$.)

\defn A sequence $a$ in $\R$ \i{converges} to $l:\R$,
$a_n\to l$ as $n\to\infty$, iff
$$ \forall\epsilon:\R^+\, \exists N\ \forall n\g N\ -\epsilon < a_n-l <
\epsilon. $$
A sequence is \i{convergent} iff it converges to some $l:\R$.

\defn An oag or ordered field is \i{Cauchy-complete} iff every Cauchy sequence
in it is convergent.

\defn An oag with halves $\Cal R$ is \i{maximal-complete} iff $\Cal R$ is
Archimedean and any monomorphism $f:\Cal R\to\Cal R'$, for any Archimedean oag
with halves $\Cal R'$, is an isomorphism.

\defn An ordered field $\Cal R$ is \i{maximal-complete} iff $\Cal R$ is
Archimedean and any monomorphism $f:\Cal R\to\Cal R'$, for any Archimedean
ordered field $\Cal R'$, is an isomorphism.

\defn An oag with halves $\Cal R$ is \i{maximum-complete} iff $\Cal R$ is
Archimedean and, for any Archimedean oag with halves $\Cal R'$, and any positive
elements $1$ of $\Cal R$ and $1'$ of $\Cal R'$, there exists a unique
monomorphism $f:\Cal R'\to\Cal R$ such that $f(1') = 1$.

\defn An ordered field $\Cal R$ is \i{maximum-complete} iff $\Cal R$ is
Archimedean and, for any Archimedean ordered field $\Cal R'$, there exists a
unique monomorphism $f:\Cal R'\to\Cal R$.

\theorem 0.39. For any Archimedean oag with halves $\Cal R$, the following
conditions are equivalent.

\item{(a)} $\Cal R$ is isomorphic to the oag of real numbers,
where the isomorphism can be chosen to map any desired positive element of $\Cal
R$ to $1$.

\item{(b)} $\Cal R$ is Cauchy-complete.

\item{(c)} $\Cal R$ is maximum-complete (as an oag with halves).

\item{(d)} $\Cal R$ is maximal-complete (as an oag with halves).

\theorem 0.40. For any Archimedean ordered field $\Cal R$, the following
conditions are equivalent.

\item{(a)} $\Cal R$ is isomorphic to the ordered field of real numbers.

\item{(b)} $\Cal R$ is Cauchy-complete.

\item{(c)} $\Cal R$ is maximum-complete (as an ordered field).

\item{(d)} $\Cal R$ is maximal-complete (as an ordered field).

\subhead{0.21. Tuples}
A \i{tuple} $u$ of length $n$ (or \i{$n$-tuple}) has components $u_1,\ldots
u_n$, where $u_1,\ldots u_n$ belong to classes $S_1,\ldots S_n$ respectively. We
write $u \equiv (u_1,\ldots u_n)$. The class of tuples is called $S_1 \times
\cdots \times S_n$.

The variables $u$,$v$,$w$ range over tuples of a fixed length, $n$. The indices
$i$,$j$ range over $\{1,\ldots n\}$.

\defn If $(S_1,=),\ldots (S_n,=)$ are sets we define equality on
$S_1 \times \cdots \times S_n$ by
$$ u = v \ \iff\ \forall i\ u_i=v_i. $$

\defn If $(S_1,=,\apart),\ldots (S_n,=,\apart)$ are sharp sets we define
apartness on $S_1 \times \cdots \times S_n$ by
$$ u \apart v \ \iff\ \exists i\ u_i\apart v_i. $$

\theorem 0.41. If $(S_1,=),\ldots (S_n,=)$ are sets, $(S_1 \times \cdots \times
S_n,=)$ is a set. If $(S_1,=,\apart),\ldots (S_n,=,\apart)$ are sharp sets,
$(S_1 \times \cdots \times S_n,=,\apart)$ is a sharp set.

\indentedlayout{

\skip\proof

We just give the proof for the last two conditions for a sharp set.

Consider any $n$-tuples $u,v,w$ such that $u \apart w$.

\ind Choose $i$ such that $u_i \apart w_i$.

\ind Then $u_i \apart v_i \OR v_i \apart w_i$,

\ind so $u \apart v \OR v \apart w$.

This shows that $\forall u,v,w\ (u \apart w \imp u \apart v \OR v \apart w)$.

Consider any $n$-tuples $u,v$.

\ind $u=v$ iff $\forall i\ u_i=v_i$ iff $\forall i\ \NOT\, u_i\apart v_i$ iff
$\NOT\exists i\ u_i \apart v_i$ iff $\NOT\, u \apart v$.

This shows that $\forall u,v\ (u=v \iff \NOT\, u \apart v)$. \qed }

\medbreak\f
From now on in this section we consider tuples of a fixed length $n$ whose
components all belong to a set $\R$, the underlying set of a substantial ordered
division algebra $\orf{}$. The sharp set of such $n$-tuples is $(\R^n,=,\apart)
\equiv (\R,=,\apart) \times \cdots \times (\R,=,\apart)$. In some places we
restrict attention to ordered fields. Later we shall restrict attention to
triples.

\defn Define the zero tuple, $\0 \equiv (0,\ldots 0)$. Addition and
subtraction of tuples of the same length, and multiplication of tuples by
elements of $\R$, are defined component-wise.

\theorem 0.42.

\item{(i)} $\forall u,v\ (u+v \apart \0 \imp u \apart \0 \OR v \apart \0)$

\item{(ii)} $\forall u,v,w\ (u \apart v \iff u+w \apart v+w)$

\item{(iii)} $\forall u\ \forall k:\R\ (ku \apart \0 \iff k \apart 0 \AND u
\apart \0)$

\indentedlayout{

\skip\proof

(i)

Consider any tuples $u,v$ such that $u+v \apart \0$.

\ind Choose $i$ such that $u_i+v_i \apart 0$.

\ind Then $u_i \apart 0 \OR v_i \apart 0$,

\ind so $u \apart \0 \OR v \apart \0$.

This shows that $\forall u,v\ (u+v \apart \0 \imp u \apart \0 \OR v \apart \0)$.

\medbreak

(ii)

For any tuples $u,v,w$,

\ind $u \apart v \iff \exists i\ u_i \apart v_i \iff \exists i\ (u+w)_i \apart
(v+w)_i \iff u+w \apart v+w$.

\medbreak

(iii)

Consider any tuple $u$ and any $k:\R$.

\ind Suppose $ku \apart \0$.

\iind Choose $i$ such that $ku_i \apart 0$.

\iind Then $k \apart 0 \AND u_i \apart 0$,

\iind so $k \apart 0 \AND u \apart \0$.

\ind This shows that $ku \apart \0 \imp k \apart 0 \AND u \apart \0$.

\ind Conversely suppose $k \apart 0 \AND u \apart \0$.

\iind Choose $i$ such that $u_i \apart 0$.

\iind Then $ku_i \apart 0$,

\iind so $ku \apart \0$.

\ind This shows that $k \apart 0 \AND u \apart \0 \imp ku \apart \0$.

This shows that $\forall u\ \forall k:\R\ (ku \apart \0 \iff k \apart 0 \AND u
\apart \0)$. \qed }

\defn The relations $\propapart$ (\i{proportionally apart from}) and $\propto$
(\i{proportional to}) between tuples of the same length are defined by
$$\eqalignno{
u \propapart v \
&\iff\ \exists i,j\ (u_i,v_j \apart 0 \and u_i\inv u_j v_j\inv v_i \apart 1)
& \cr
&\iff\ \exists i,j\ (u_i \apart 0 \and v_i u_i\inv u_j \apart v_j) & \cr
&\iff\ \exists i,j\ (v_j \apart 0 \and u_j v_j\inv v_i \apart u_i) & \cr
&\iff\ u \apart \0 \and
\forall i\ (u_i \apart 0 \imp \exists j\ v_i u_i\inv u_j \apart v_j) & \cr
&\iff\ v \apart \0 \and
\forall j\ (v_j \apart 0 \imp \exists i\ u_j v_j\inv v_i \apart u_i) & \cr
}$$
$$\eqalignno{
u \propto v \
&\iff\ \forall i,j\ (u_i,v_j \apart 0 \imp u_i\inv u_j v_j\inv v_i = 1) & \cr
&\iff\ \forall i,j\ (u_i \apart 0 \imp v_i u_i\inv u_j = v_j) & \cr
&\iff\ \forall i,j\ (v_j \apart 0 \imp u_j v_j\inv v_i = u_i) & \cr
&\iff\ (u \apart \0 \imp \exists t:\R\ tu = v) & \cr
&\iff\ (v \apart \0 \imp \exists t:\R\ tv = u) & \cr
}$$

\defn Reversed versions of these relations, $\propfromapart$ and $\propfrom$,
are defined the same way but with all multiplications reversed:
$$\eqalign{
u \propfromapart v \
&\iff\ \exists i,j\ (u_i,v_j \apart 0 \and v_i v_j\inv u_j u_i\inv \apart 1) \cr
&\iff\ \exists i,j\ (u_i \apart 0 \and u_j u_i\inv v_i \apart v_j) \cr
&\iff\ \exists i,j\ (v_j \apart 0 \and v_i v_j\inv u_j \apart u_i) \cr
&\iff\ u \apart \0 \and
\forall i\ (u_i \apart 0 \imp \exists j\ u_j u_i\inv v_i \apart v_j) \cr
&\iff\ v \apart \0 \and
\forall j\ (v_j \apart 0 \imp \exists i\ v_i v_j\inv u_j \apart u_i) \cr
}$$
$$\eqalign{
u \propfrom v \
&\iff\ \forall i,j\ (u_i,v_j \apart 0 \imp v_i v_j\inv u_j u_i\inv
= 1) \cr
&\iff\ \forall i,j\ (u_i \apart 0 \imp u_j u_i\inv v_i = v_j) \cr
&\iff\ \forall i,j\ (v_j \apart 0 \imp v_i v_j\inv u_j= u_i) \cr
&\iff\ (u \apart \0 \imp \exists t:\R\ ut = v) \cr
&\iff\ (v \apart \0 \imp \exists t:\R\ vt = u) \cr
}$$

\bigbreak\f
It is often useful to think of tuples as representing \i{vectors}; then the
relations $\propapart$ and $\propto$ are relevant to them: $u \propto v$ means
that $u$ and $v$, considered as vectors, are parallel, and $u \propapart v$
means that $u$ and $v$ are not parallel (however, it is $\propapart$ that is a
positive relation and $\propto$ is its negation).

On the other hand, sometimes tuples are used to represent \i{dual vectors} (and
in that case the relations $\propfromapart$ and $\propfrom$ are relevant to them
instead). If we using a field rather than a division algebra then the
distinction between vectors and dual vectors disappears. Making multiplication
commutative has a similar effect to adding a metric in a vector space.

\theorem 0.43.

\item{(i)} The five conditions for $\propapart$ are equivalent

\item{(ii)} $\forall u,v\ (u \propapart v \imp u,v \apart \0)$

\item{(iii)} The five conditions for $\propto$ are equivalent

\item{(iv)} $\propto$ is the negation of $\propapart$

\item{(v)} $\forall u,v\ \forall i,j\ (u_i,v_j \apart 0 \imp
(u_j,v_i \apart 0 \OR u_i\inv u_j v_j\inv v_i \apart 1))$

\item{(vi)} $\forall u,v\ \forall i,j\ (u_i,v_j \apart 0 \imp (u_j v_j\inv v_i
\apart u_i \iff v_i u_i\inv u_j \apart v_j))$

\medskip\f
The reversed relations, $\propfromapart$ and $\propfrom$, satisfy the same
propositions, but with the multiplications reversed in parts~(v,vi).

\indentedlayout{

\skip\proof

(i)

Consider any triples $u,v$.

\ind Theorem~0.23(xxxii) gives $(a) \imp (b) \and (c)$.

\ind Assume condition~$(b)$.

\iind Choose $i,j$ such that $u_i \apart 0$ and $v_i u_i\inv u_j \apart v_j$.

\iind Then $v_i u_i\inv u_j \apart 0 \OR 0 \apart v_j$.

\iind Suppose $v_i u_i\inv u_j \apart 0$.

\iiind Then $u_j,v_i \apart 0$,

\iiind so $v_i\inv v_j u_j\inv u_i \apart 1$,

\iiind so $u_j\inv u_i v_i\inv v_j \apart 1$,

\iiind so $\exists i,j\ (u_j,v_i \apart 0 \and u_j\inv u_i v_i\inv v_j \apart
1)$, which is equivalent to condition~$(a)$.

\iind This shows that $v_i u_i\inv u_j \apart 0 \imp (a)$.

\iind Suppose $0 \apart v_j$.

\iiind Then $v_j \inv v_i u_i\inv u_j \apart 1$,

\iiind so $u_i\inv u_j v_j \inv v_i \apart 1$,

\iiind so $\exists i,j\ (u_i,v_j \apart 0 \and u_i\inv u_j v_j\inv v_i \apart
1)$, i.e., condition~$(a)$.

\iind This shows that $0 \apart v_j \imp (a)$.

\iind Thus condition~$(a)$ holds in both cases.

\ind This shows that $(b) \imp (a)$.

\ind Similarly $(c) \imp (a)$.

\ind It is immediate that $(d) \imp (b)$ and $(e) \imp (c)$.

\ind Assume condition~$(b)$.

\iind Choose $i,j$ such that $u_i \apart 0$ and $v_i u_i\inv u_j \apart v_j$.

\iind Then $u \apart \0$.

\iind Consider any $k$ such that $u_k \apart 0$.

\iiind Then $v_i u_i\inv u_j \apart v_k u_k\inv u_j \OR v_k u_k\inv u_j \apart
v_j$.

\iiind If $v_k u_k\inv u_j \apart v_j$ then $\exists l\ v_k u_k\inv u_l \apart
v_l$.

\iiind Suppose $v_i u_i\inv u_j \apart v_k u_k\inv u_j$.

\iiiind Then $v_i u_i\inv \apart v_k u_k\inv$,

\iiiind so $v_i \apart v_k u_k\inv u_i$,

\iiiind so $\exists l\ v_k u_k\inv u_l \apart v_l$.

\iiind This shows that $v_i u_i\inv u_j \apart v_k u_k\inv u_j \imp \exists l\
v_k u_k\inv u_l \apart v_l$.

\iiind Thus in both cases $\exists l\ v_k u_k\inv u_l \apart v_l$.

\iind This shows that $\forall k\ (u_k \apart 0 \imp \exists l\ v_k u_k\inv
u_l \apart v_l)$.

\iind Thus condition~$(d)$ holds.

\ind This shows that $(b) \imp (d)$.

\ind Similarly $(c) \imp (e)$.

This proves the equivalence of the conditions~$(a)$--$(e)$ for $\propapart$.

\medbreak

(ii) is immediate.

\medbreak

(iii)

Consider any triples $u,v$.

\ind Conditions~$(a)$--$(c)$ are the negations of conditions~$(a)$--$(c)$ for
$\propapart$, so they are equivalent.

\ind Assume condition~$(b)$.

\iind Suppose $u \apart \0$.

\iiind Choose an index $i$ such that $u_i \apart 0$.

\iiind By condition~(b) $\forall j\ v_i u_i\inv u_j = v_j$,

\iiind so $(v_i u_i\inv)u = v$.

\iiind Thus $\exists t:\R\ tu = v$.

\iind This shows that $u \apart \0 \imp \exists t:\R\ tu = v$, i.e.,
condition~$(d)$.

\ind This shows that $(b) \imp (d)$.

\ind Assume condition~$(d)$.

\iind Consider any indices $i,j$ such that $u_i \apart 0$.

\iiind Then $u \apart \0$,

\iiind so by condition~(d) $\exists t:\R\ tu = v$.

\iiind Choose such a $t$.

\iiind Then $tu_i = v_i$,

\iiind so $t = v_i u_i\inv$,

\iiind so $v_i u_i\inv u_j = v_j$.

\iind This shows that $\forall i,j\ (u_i \apart 0 \imp v_i u_i\inv u_j =
v_j)$, i.e., condition~$(b)$.

\ind This shows that $(d) \imp (b)$.

\ind Similarly $(c) \imp (e)$ and $(e) \imp (c)$.

This proves the equivalence of the conditions~$(a)$--$(e)$ for $\propto$.

\medbreak

(iv) is immediate.

\medbreak

(v)

Consider any tuples $u,v$ and any indices $i,j$ such that $u_i,v_j \apart 0$.

\ind Since $v_j \apart 0$ we have $v_j \apart v_i u_i\inv u_j \OR
v_i u_i\inv u_j \apart 0$.

\ind If $v_i u_i\inv u_j \apart 0$ then $u_j,v_i \apart 0$.

\ind Suppose $v_j \apart v_i u_i\inv u_j$.

\iind Then $1 \apart v_j\inv v_i u_i\inv u_j$,

\iind so $u_i\inv u_j v_j\inv v_i \apart 1$.

\ind This shows that $v_j \apart v_i u_i\inv u_j \imp
u_i\inv u_j v_j\inv v_i \apart 1$.

\ind Thus $u_j,v_i \apart 0 \OR u_i\inv u_j v_j\inv v_i \apart 1$.

This shows that $\forall u,v\ \forall i,j\ (u_i,v_j \apart 0 \imp (u_j,v_i
\apart 0 \OR u_i\inv u_j v_j\inv v_i \apart 1))$.

\medbreak

(vi)

Consider any tuples $u,v$ and any $i,j$ such that $u_i,v_j \apart 0$.

\ind Then $u_j v_j\inv v_i \apart u_i
\iff u_i\inv u_j v_j\inv v_i \apart 1
\iff v_j\inv v_i u_i\inv u_j \apart 1
\iff v_i u_i\inv u_j \apart v_j$.

This shows that $\forall u,v\ \forall i,j\ (u_i,v_j \apart 0 \imp (u_j v_j\inv
v_i \apart u_i \iff v_i u_i\inv u_j \apart v_j))$.

\medbreak

The propositions about the reversed relations follow identically, with all
multiplications reversed. \qed }

\theorem 0.44. $\propapart$ satisfies a slightly weakened version of the
conditions~ (a)--(c) for a distinction relation,

\item{(a)} $\forall u,v\ (u \propapart v \imp u \apart v)$

\item{(b)} $\forall u,v\ (u \propapart v \imp v \propapart u)$

\item{(c$'$)} $\forall u,v,w\ (u \propapart w \and v \apart \0 \imp
u \propapart v \OR v \propapart w)$

\medskip\f
and we have slightly modified consequences,

\item{(i)} $\forall u,v\ (u=v \imp u \propto v)$

\item{(ii)} $\forall u,v\ (u \propto v \imp v \propto u)$

\item{(iii)} $\forall u,v,w\ (u \apart \0 \and u \propto v \and v \propapart w
\imp u \propapart w)$

\item{(iv)} $\forall u,v,w\ (u \propapart v \and v \propto w \and w \apart \0
\imp u \propapart w)$

\item{(v)} $\forall u,v,w\ (u \propto v \and v \apart \0 \and v \propto w \imp
u \propto w)$

\item{(vi)} $\propapart$ respects apartness

\item{(vii)} $\propto$ respects equality

\item{(viii)} For any $n\ge 1$, $\forall v_1,\ldots v_n\ (\forall^{\ne} k,l\
v_k \propapart v_l \imp \forall u\!\apart\!\0\ \exists k\ u \propapart
v_1,\ldots \widehat{v_k} \ldots v_n)$

\item{(ix)} If the dimensionality is at least $2$ then, for any $m,n\ge 0$,
\newline $\forall u_1,\ldots u_m\!\apart\!\0\ \exists v_1,\ldots v_n\
(\forall^{\ne} k,l\ v_k \propapart v_l \and u_1,\ldots u_m \propapart v_1,\ldots
v_n)$

\medskip\f
where $u_1,\ldots u_m,v_1,\ldots v_n$ are all tuples and $v_1,\ldots
\widehat{v_k} \ldots v_n$ means $v_1,\ldots v_n$ with $v_k$ omitted.

The reversed relations, $\propfromapart$ and $\propfrom$, satisfy the same
propositions.

\indentedlayout{

\proof Mostly straightforward. For (viii) use induction on $n$. I shall prove
the last one.

(ix)

Assume the dimensionality is at least $2$.

Define an inductive hypothesis $P_{mn}$, for any $m,n\ge0$, as \newline
${\forall u_1,\ldots u_m\!\apart\!\0}\ \exists v_1,\ldots v_n\ (\forall^{\ne}
k,l\ v_k \propapart v_l \and u_1,\ldots u_m \propapart v_1,\ldots v_n)$.

Consider any $n\ge 0$.

\ind Choose tuples $v_k \equiv (1,k,0,\ldots 0)$, for $k:\set{1,\ldots n}$.

\ind Then $\forall^{\ne} k,l\ v_k \propapart v_l$ (by taking $i=1$, $j=2$).

\ind This proves $P_{0n}$.

This shows that $\forall n\!\ge\!0\ P_{0n}$.

Consider any $m,n\ge 0$ such that $P_{m,n+1}$ holds.

\ind Consider any tuples $u_1,\ldots u_{m+1} \apart \0$.

\iind By $P_{m,n+1}$ choose tuples $v_1,\ldots v_{n+1}$ such that
$\forall^{\ne} k,l:\set{1,\ldots n+1}\ v_k \propapart v_l$ and $u_1,\ldots u_m
\propapart v_1,\ldots v_{n+1}$.

\iind By part~(viii) choose $k:\set{1,\ldots n+1}$ such that $u_{m+1}
\propapart v_1,\ldots \widehat{v_k} \ldots v_{n+1}$.

\iind Thus $u_1,\ldots u_m,u_{m+1} \propapart v_1,\ldots \widehat{v_k} \ldots
v_{n+1}$.

\iind Thus $\exists w_1,\ldots w_n\ (\forall^{\ne} k,l\ w_k \propapart w_l \and
u_1,\ldots u_{m+1} \propapart w_1,\ldots w_n)$.

\ind This proves $P_{m+1,n}$.

This shows that $\forall m,n\!\ge\!0\ (P_{m,n+1} \imp P_{m+1,n})$.

Hence by induction $\forall m,n\!\ge\!0\ P_{mn}$, as required.

\medbreak

The propositions about the reversed relations follow identically, with all
multiplications reversed. \qed }

\theorem 0.45.

\item{(i)} $\forall u,v,w\ (u+v \propapart w \imp u \propapart w \OR v
\propapart w)$

\item{(ii)} $\forall u,v,w\ (u \propto w \and v \propto w \imp u+v \propto w)$

\item{(iii)} $\forall u,v\ \forall k:\R\ (u \propapart v \and k \apart 0
\imp ku \propapart v)$

\item{(iv)} $\forall u,v\ \forall k:\R\ (u \propto v \imp ku \propto v)$

\item{(v)} $\forall u,v,w\ (u \propapart w \and v \propto w \imp u+v \propapart
w \and u-v \propapart w)$

\medskip\f
The reversed relations, $\propfromapart$ and $\propfrom$, satisfy the same
propositions, but with $ku$ replaced by $uk$.

\indentedlayout{

\skip\proof

(i)

Consider any tuples $u,v,w$ such that $u+v \propapart w$.

\ind Choose $i,j$ such that $u_i+v_i \apart 0$ and $w_j \apart 0$ and
$(u_i+v_i)\inv (u_j+v_j) w_j\inv w_i \apart 1$.

\ind Then $(u_j+v_j) w_j\inv w_i \apart u_i+v_i$,

\ind so by theorem~0.8(xii) $u_j w_j\inv w_i \apart u_i \OR v_j w_j\inv w_i
\apart v_i$,

\ind so $u \propapart w \OR v \propapart w$.

This shows that $\forall u,v,w\ (u+v \propapart w \imp u \propapart w \OR v
\propapart w)$.

\medbreak

(ii) follows from (i).

\medbreak

(iii)

Consider any tuples $u,v$ and any $k:\R$, such that $u \propapart v$ and $k
\apart 0$.

\ind Choose $i,j$ such that $u_i \apart 0$ and $v_j \apart 0$ and $u_i\inv u_j
v_j\inv v_i \apart 1$.

\ind Then $ku_i \apart 0$ and $u_i\inv k\inv k u_j v_j\inv v_i \apart 1$,

\ind so $ku \propapart v$.

This shows that $\forall u,v\ (u \propapart v \and k \apart 0 \imp ku \propapart
v)$.

\medbreak

(iv)

Consider any tuples $u,v$ and any $k:\R$, such that $u \propto v$.

\ind Consider any $i,j$ such that $ku_i,v_j \apart 0$.

\iind Then $k,u_i \apart 0$,

\iind so $u_i\inv u_j v_j\inv v_i = 1$,

\iind so $u_i\inv k\inv k u_j v_j\inv v_i = 1$.

\ind This shows that $\forall i,j\ (ku_i,v_j \apart 0 \imp u_i\inv k\inv k u_j
v_j\inv v_i = 1)$,

\ind i.e., $ku \propto v$.

This shows that $\forall u,v\ \forall k:\R\ (u \propto v \imp ku \propto v)$.

\medbreak

(v)

Consider any tuples $u,v,w$ such that $u \propapart w$ and $v \propto w$.

\ind From the first hypothesis, by part~(i), $u-v \propapart w \OR v \propapart
w$.

\ind By the second hypothesis we can rule out the second disjunct,

\ind giving $u-v \propapart w$.

\ind By part~(iv), $-v \propto w$,

\ind so we similarly have $u+v \propapart w$.

This shows that $\forall u,v,w\ (u \propapart w \and v \propto w \imp u+v
\propapart w \and u-v \propapart w)$.

\medbreak

The propositions about the reversed relations follow identically, with all
multiplications reversed. \qed }

\theorem 0.46. If $\orf{}$ is an ordered \i{field} then

\item{(i)} $\forall u,v\ (u \propapart v \iff u \propfromapart v \iff \exists
i,j\ u_iv_j \apart u_jv_i)$

\item{(ii)} $\forall u,v\ (u \propto v \iff u \propfrom v \iff \forall i,j\
u_iv_j = u_jv_i)$

\indentedlayout{

\skip\proof

(i)

Consider any tuples $u,v$.

\ind It is immediate that $u \propapart v \iff u \propfromapart v$.

\ind Suppose $u \propapart v$.

\iind Choose $i,j$ such that $u_i \apart 0$ and $v_i u_i\inv u_j \apart v_j$.

\iind Since multiplication is commutative this implies $u_j v_i \apart u_i
v_j$,

\iind so $\exists i,j\ u_iv_j \apart u_jv_i$.

\ind This shows that $u \propapart v \imp \exists i,j\ u_iv_j \apart u_jv_i$.

\ind Conversely suppose $\exists i,j\ u_iv_j \apart u_jv_i$.

\iind Choose such $i,j$.

\iind Then $u_iv_j \apart 0 \OR 0 \apart u_jv_i$.

\iind Suppose $u_iv_j \apart 0$.

\iiind Then $u_i,v_j \apart 0$,

\iiind so since multiplication is commutative $u_i\inv u_j v_j\inv v_i =
v_j\inv u_i\inv u_j v_i \apart 1$.

\iiind Thus $\exists i,j\ (u_i,v_j \apart 0 \and u_i\inv u_j v_j\inv v_i \apart
1)$,

\iiind i.e., $u \propapart v$.

\iind This shows that $u_iv_j \apart 0 \imp u \propapart v$.

\iind Similarly $0 \apart u_jv_i \imp u \propapart v$.

\iind Thus in both cases $u \propapart v$.

\ind This shows that $\exists i,j\ u_iv_j \apart u_jv_i \imp u \propapart v$.

This shows that $\forall u,v\ (u \propapart v \iff u \propfromapart v \iff
\exists i,j\ u_iv_j \apart u_jv_i)$.

\medbreak

(ii)

For any tuples $u,v$,

\ind $u \propfrom v \iff u \propto v \iff \NOT\, u \propapart v \iff \NOT
\exists i,j\ u_iv_j \apart u_jv_i \iff \forall i,j\ u_iv_j = u_jv_i$.

\qed }

\defn A relation $\isosense$ is defined on tuples of the same length by
$$\eqalignno{
u \isosense v &\iff u \apart \0 \and \exists t\!>\!0\ tu = v & \cr
&\iff v \apart \0 \and \exists t\!>\!0\ tv = u. &
}$$
This means that $u$ and $v$ are pointing in the same direction. A reversed
version of this relation, $\isosensefrom$, is defined by
$$\eqalign{
u \isosensefrom v &\iff u \apart \0 \and \exists t\!>\!0\ ut = v \cr
&\iff v \apart \0 \and \exists t\!>\!0\ vt = u.
}$$

\theorem 0.47.

\item{(i)} The two conditions for $\isosense$ are equivalent.

\item{(ii)} $\isosense$ is an equivalence relation on tuples apart from $\0$.

\item{(iii)} $\forall u\ \forall k:\R\ (ku \isosense u \iff k > 0 \and u
\apart \0)$

\item{(iv)} $\forall u,v\!\apart\!\0\ (u \propto v \iff u \isosense v \OR u
\isosense -v)$

\item{(v)} $\forall u,v,w\ (u \isosense v,w \imp u \isosense v+w)$

\item{(vi)} $\forall u,v\ (u \isosense v \imp -u \isosense -v)$

\medskip\f
The reversed relation, $\isosensefrom$, satisfies the same propositions (with
$ku$ replaced by $uk$ and $\propto$ replaced by $\propfrom$).

\indentedlayout{

\skip\proof

(i)

Consider any tuples $u,v$.

\ind Assume condition~$(a)$ for $\isosense$.

\iind Choose $t>0$ such that $tu=v$.

\iind Then $u,v\apart\0$,

\iind and $t\inv > 0$ and $t\inv v = u$,

\iind so condition~$(b)$ holds.

\ind This shows that $(a)\imp(b)$.

\ind The converse is similar.

This shows that the two conditions for $\isosense$ are equivalent.

\medbreak

(ii)

For any tuples $u,v \apart \0$ such that $u=v$, we have $1u=u=v$, so $u
\isosense v$.

Symmetry, $\forall u,v\ (u \isosense v \imp v \isosense u)$, follows from the
equivalence of the two conditions, $(a)$ and $(b)$.

Consider any tuples $u,v,u$ such that $u \isosense v$ and $v \isosense w$.

\ind Choose $s,t>0$ such that $su=v$ and $tv=w$.

\ind Now $u \apart \0$ and $ts > 0$ and $tsu=w$,

\ind so $u \isosense w$.

This shows that $\forall u,v,w\ (u \isosense v \and v \isosense w \imp u
\isosense w)$.

Thus $\isosense$ is an equivalence relation on tuples apart from $\0$.

\medbreak

(iii)

Consider any tuple $u$ and any $k:\R$.

\ind It is immediate that $k > 0 \and u \apart \0 \imp ku \isosense u$.

\ind Conversely suppose $ku \isosense u$.

\iind Then $u \apart \0$.

\iind Choose $t > 0$ such that $tu = ku$.

\iind Then $t = k$, so $k > 0$.

\ind This shows that $ku \isosense u \imp k > 0 \and u \apart \0$.

This shows that $\forall u\ \forall k:\R\ (ku \isosense u \iff k > 0 \and u
\apart \0)$.

\medbreak

(iv)

Consider any tuples $u,v \apart \0$.

\ind Suppose $u \propto v$.

\iind Since $u \apart \0$ choose $t:\R$ such that $tu = v$.

\iind Since $v \apart \0$ theorem~0.42(iii) gives $t \apart 0$.

\iind If $t > 0$ then $u \isosense v$.

\iind If $t < 0$ then $(-t)u = -v$, so $u \isosense -v$.

\iind Thus $u \isosense v \OR u \isosense -v$.

\ind This shows that $u \propto v \imp u \isosense v \OR u \isosense -v$.

\ind Conversely it is immediate that $u \isosense v \imp u \propto v$.

\ind If $u \isosense -v$ then $u \propto -v$, so by theorem~0.45(iv) $u \propto
v$.

\ind Thus $u \isosense v \OR u \isosense -v \imp u \propto v$.

This shows that $\forall u,v\apart\0\ (u \propto v \iff u \isosense v \OR u
\isosense -v)$.

\medbreak

(v)

Consider any tuples $u,v,w$ such that $u \isosense v,w$.

\ind Then $u \apart \0$.

\ind Choose $s,t > 0$ such that $su = v$ and $tu = w$.

\ind Then $s+t > 0$ and $(s+t)u = v+w$.

\ind So $u \isosense v+u$.

This shows that $\forall u,v,w\ (u \isosense v,w \imp u \isosense v+w)$.

\medbreak

(vi)

Consider any tuples $u,v$ such that $u \isosense v$.

\ind Then $u \apart \0$, so $-u \apart \0$.

\ind Choose $t > 0$ such that $tu = v$.

\ind Then $t(-u) = -tu = -v$.

\ind Thus $-u \isosense -v$.

This shows that $\forall u,v\ (u \isosense v \imp -u \isosense -v)$.

\medbreak

The propositions about the reversed relation $\isosensefrom$ follow identically,
with all multiplications reversed. \qed }

\defn For any $n$, the inner product is defined on $n$-tuples by
$$ \forall u,v\ \ u \cdot v \equiv \sum_{i=1}^n u_i v_i. $$

\theorem 0.48.

\item{(i)} $\forall u,v,w\ (u+v) \cdot w = u \cdot w + v \cdot w$

\item{(ii)} $\forall u,v,w\ u \cdot (v+w) = u \cdot v + u \cdot w$

\item{(iii)} $\forall u,v\ \forall k:\R\ (ku) \cdot v = k(u \cdot v)$

\item{(iv)} $\forall u,v\ \forall k:\R\ u \cdot (vk) = (u \cdot v)k$

\item{(v)} $\forall u,v\ (u \cdot v \apart 0 \imp u,v \apart \0)$

\item{(vi)} $\forall u,u',v,v'\ (u \cdot v \apart u' \cdot v' \imp u \apart u'
\OR v \apart v')$

\item{(vii)} $\forall u\ u \cdot u \ge 0$

\item{(viii)} $\forall u\ (u \apart \0 \iff u \cdot u > 0)$

\item{(ix)} $\forall u,v\ (u \cdot v < 0 \imp u \apart v)$

\item{(x)} if the dimensionality is at least $2$ then $\forall u\!\apart\!\0\
\exists v\!\apart\!\0\ u \cdot v = 0$

\item{(xi)} $\forall u,v\ (u \isosense v \iff u \propto v \and u \cdot v > 0)$

\indentedlayout{

\proof

(i--iv) are immediate.

\medbreak

(v)

Consider any tuples $u,v$ such that $u \cdot v \apart 0$.

\ind Choose $i$ such that $u_i v_i \apart 0$.

\ind Then $u_i,v_i \apart 0$,

\ind so $u,v \apart \0$.

This shows that $\forall u,v\ (u \cdot v \apart 0 \imp u,v \apart \0)$.

\medbreak

(vi)

Consider any tuples $u,u',v,v'$ such that $u \cdot v \apart u' \cdot v'$.

\ind Choose $i$ such that $u_i v_i \apart u'_i v'_i$.

\ind Then $u_i \apart u'_i \OR v_i \apart v'_i$,

\ind so $u \apart v \OR u' \apart v'$.

This shows that $\forall u,u',v,v'\ (u \cdot v \apart u' \cdot v' \imp u \apart
u' \OR v \apart v')$.

\medbreak

(vii) is immediate.

\medbreak

(viii)

Consider any tuple $u$.

\ind Suppose $u \apart \0$.

\iind Choose $i$ such that $u_i \apart 0$.

\iind Then $u \cdot u \ge u_i^2 > 0$.

\ind This shows that $u \apart \0 \imp u \cdot u > 0$.

\ind Conversely suppose $u \cdot u > 0$.

\iind Choose $i$ such that $u_i^2 > 0$.

\iind Then $u_i \apart 0$,

\iind so $u \apart \0$.

\ind This shows that $u \cdot u > 0 \imp u \apart \0$.

This shows that $\forall u\ (u \apart \0 \iff u \cdot u > 0)$.

\medbreak

(ix)

Consider any tuples $u,v$ such that $u \cdot v < 0$.

\ind By part~(vii) $u \cdot u \ge 0$,

\ind so by parts~(ii,iv) $u \cdot (u-v) > 0$,

\ind so by part~(v) $u-v \apart \0$,

\ind so $u \apart v$.

This shows that $\forall u,v\ (u \cdot v < 0 \imp u \apart v)$.

\medbreak

(x)

Suppose the dimensionality is at least $2$.

\ind Consider any tuple $u \apart \0$.

\iind Choose an index $i$ such that $u_i \apart 0$.

\iind Choose another index, $j$.

\iind Define a tuple $v$ by $v_i \equiv u_i\inv u_j$ and $v_j \equiv -1$, with
all other components $0$.

\iind Then $v \apart \0$ and $u \cdot v = u_iv_i + u_jv_j = u_j - u_j = 0$.

\iind Thus $\exists v\!\apart\!\0\ u \cdot v = 0$.

\ind This shows that $\forall u\!\apart\!\0\ \exists v\!\apart\!\0\ u \cdot v =
0$.

This proves part~(x).

\medbreak

(xi)

Consider any tuples $u,v$.

\ind Suppose $u \isosense v$.

\iind Then $v \apart \0$.

\iind Choose $t > 0$ such that $tv=u$.

\iind Then $u \propto v$

\iind and by part~(viii) $u \cdot v = tv \cdot v > 0$.

\ind This shows that $u \isosense v \imp u \propto v \and u \cdot v > 0$.

\ind Conversely suppose $u \propto v$ and $u \cdot v > 0$.

\iind By part~(v) $v \apart \0$,

\iind so choose $t:\R$ such that $tv=u$.

\iind Then $tv\cdot v = u \cdot v > 0$,

\iind so by part~(viii) $t > 0$,

\iind so $u \isosense v$.

\ind This shows that $u \propto v \and u \cdot v > 0 \imp u \isosense v$.

This shows that $\forall u,v\ (u \isosense v \iff u \propto v \and u \cdot v >
0)$. \qed }

\theorem 0.49.

\item{(i)} $\forall u,v\ (u,v \apart \0 \imp u\cdot v \apart 0 \OR u \propapart
v)$

\item{(ii)} $\forall u,v\ (u \cdot v > 0 \imp v \cdot u > 0 \OR u \propapart v)$

\item{(iii)} $\forall u,v,w\ (u \cdot v > 0 \and v \cdot w > 0 \imp u \cdot w
> 0 \OR u \propapart v)$

\item{(iv)} $\forall u,v,w\ (u \apart \0 \and v \cdot w \apart 0 \imp u \cdot w
\apart 0 \OR u \propapart v)$

\item{(v)} $\forall u,v\ (u \apart \0 \imp (\exists w\ (u \cdot w = 0 \and
v \cdot w \apart 0) \iff u \propapart v))$

\item{(vi)} $\forall u,v\ (u\apart\0 \imp (\forall w\ (u\cdot w=0 \imp
v\cdot w=0) \iff u \propto v))$

\medskip\f
The reversed relations, $\propfromapart$ and $\propfrom$, satisfy the same
propositions, but with all inner products reversed (i.e., $u \cdot v \mapsto v
\cdot u$).

\indentedlayout{

\proof

(i)

Consider any tuples $u,v \apart \0$.

\ind By theorem~0.48(viii) $v \cdot v > 0$.

\ind Choose $j$ such that $v_j \apart 0$.

\ind Define $t \equiv u_j v_j\inv : \R$.

\ind Since $u \apart \0$ we have $u \apart tv \OR tv \apart \0$.

\ind Suppose $tv \apart \0$.

\iind Then $t \apart 0$,

\iind so $tv \cdot v = t(v \cdot v) \apart 0$,

\iind so $tv \cdot v \apart u \cdot v \OR u \cdot v \apart 0$,

\iind so $tv \apart u \OR u \cdot v \apart 0$.

\ind This shows that $tv \apart \0 \imp tv \apart u \OR u \cdot v \apart 0$.

\ind If $u \apart tv$ then $\exists i\ u_i \apart u_j v_j\inv v_i$, so $u
\propapart v$.

\ind Hence in any case $u \cdot v \apart 0 \OR u \propapart v$.

This shows that $\forall u,v\ (u,v \apart \0 \imp u\cdot v \apart 0 \OR u
\propapart v)$.

\medbreak

(ii)

Consider any tuples $u,v,w$ such that $u \cdot v > 0$.

\ind By theorem~0.48(v,viii) $u,v \apart \0$ and $u \cdot u > 0$ and $v \cdot v
> 0$,

\ind so choose $j$ such that $v_j \apart 0$.

\ind Define $t \equiv u_j v_j\inv : \R$.

\ind Since $u \cdot v > 0$ we have $u \cdot v > tv\cdot v \OR tv\cdot v > 0$,

\ind so $u \apart tv \OR t > 0$.

\ind Suppose $t > 0$.

\iind Since $u \cdot u > 0$ we have $u \cdot u > tv \cdot u \OR tv \cdot u >
0$,

\iind so $u \apart tv \OR v \cdot u > 0$.

\ind This shows that $t > 0 \imp u \apart tv \OR v \cdot u > 0$.

\ind If $u \apart tv$ then $\exists i\ u_i \apart u_j v_j\inv v_i$, so $u
\propapart v$.

\ind Hence in any case $v \cdot u > 0 \OR u \propapart v$.

This shows that $\forall u,v\ (u \cdot v > 0 \imp v \cdot u > 0 \OR u \propapart
v)$.

\medbreak

(iii)

Consider any tuples $u,v,w$ such that $u \cdot v > 0$ and $v \cdot w > 0$.

\ind Then $u \apart \0$,

\ind so choose $i$ such that $u_i \apart 0$.

\ind Define $t \equiv v_i u_i\inv$.

\ind Since $v \cdot w > 0$ we have $v \cdot w > tu\cdot w \OR tu\cdot w > 0$,

\ind so $v \apart tu \OR tu\cdot w > 0$.

\ind Suppose $tu \cdot w > 0$.

\iind Then $t, u \cdot w > 0 \OR t, u \cdot w < 0$,

\iind Suppose $t < 0$.

\iiind Then $v \cdot v \ge 0 > tu \cdot v$,

\iiind so $v \apart tu$.

\iind This shows that $t < 0 \imp v \apart tu$.

\iind Hence $u \cdot w > 0 \OR v \apart tu$.

\ind This shows that $tu \cdot w > 0 \imp u \cdot w > 0 \OR v \apart tu$.

\ind Hence $u \cdot w > 0 \OR v \apart tu$.

\ind If $v \apart tu$ then $\exists j\ v_j \apart v_i u_i\inv u_j$, so $u
\propapart v$.

\ind Thus $u \cdot w > 0 \OR u \propapart v$.

This shows that $\forall u,v,w\ (u \cdot v > 0 \and v \cdot w > 0 \imp u \cdot w
> 0 \OR u \propapart v)$.

\medbreak

(iv)

Consider any tuples $u,v,w$ such that $u \apart \0$ and $v \cdot w \apart 0$.

\ind Choose $i$ such that $u_i \apart 0$.

\ind Since $v \cdot w \apart 0$ we have $v \cdot w \apart v_i u_i\inv (u
\cdot w) \OR v_i u_i\inv (u \cdot w) \apart 0$.

\ind Now, $v_i u_i\inv (u \cdot w) \apart 0 \imp u \cdot w \apart 0$.

\ind Suppose $v \cdot w \apart v_i u_i \inv (u \cdot w)$.

\iind This means $\sum_j v_j w_j \apart v_i u_i\inv \sum_j u_j w_j =
\sum_j v_i u_i\inv u_j w_j$,

\iind so choose $j$ such that $v_j w_j \apart v_i u_i\inv u_j w_j$.

\iind Then $v_j \apart v_i u_i\inv u_j$,

\iind so $u \propapart v$.

\ind This shows that $u \cdot w \apart v_i u_i \inv (u \cdot w) \imp
u \propapart v$.

\ind Thus $u \cdot w \apart 0 \OR u \propapart v$.

This shows that $\forall u,v,w\ (u \apart \0 \and v \cdot w \apart 0 \imp u
\cdot w \apart 0 \OR u \propapart v)$.

\medbreak

(v)

Consider any tuples $u,v$ such that $u \apart \0$.

\ind Suppose $\exists w\ (u \cdot w = 0 \and v \cdot w \apart 0)$.

\iind Choose such a tuple $w$.

\iind By part~(iv) $u \propapart v$.

\ind This shows that $\exists w\ (u \cdot w = 0 \and v \cdot w \apart 0) \imp
u \propapart v$.

\ind Conversely suppose $u \propapart v$.

\iind Choose $i,j$ such that $u_i \apart 0$ and $v_i u_i\inv u_j \apart v_j$.

\iind Then $i \ne j$,

\iind so define a tuple $w$ by $w_i \equiv -u_i\inv u_j$ and $w_j \equiv 1$,
with all other components $0$.

\iind Then $u \cdot w = u_iw_i + u_jw_j = -u_j + u_j = 0$,

\iind and $v \cdot w = v_iw_i + v_jw_j = -v_iu_i\inv u_j + v_j \apart 0$.

\iind Thus $\exists w\ (u \cdot w = 0 \and v \cdot w \apart 0)$.

\ind This shows that $u \propapart v \imp \exists w\ (u \cdot w = 0 \and v
\cdot w \apart 0)$.

This shows that $\forall u,v\ (u \apart \0 \imp (\exists w\ (u \cdot w = 0 \and
v \cdot w \apart 0) \iff u \propapart v))$.

\medbreak

(vi) follows by contraposition from part~(v).

\medbreak

The propositions about the reversed relations follow identically, with all
multiplications and inner products reversed. \qed }

\theorem 0.50. If $\orf{}$ is an ordered \i{field},

\item{} $\forall u,v,w\ (v \propto w \imp (u\cdot v)w = (u \cdot w)v)$

\indentedlayout{

\skip\proof

Consider any tuples $u,v,w$ such that $v \propto w$.

\ind For any $i$, $((u\cdot v)w)_i = \sum_j u_j v_j w_i = \sum_j u_j v_i w_j =
((u \cdot w)v)_i$.

\ind Thus $(u\cdot v)w = (u \cdot w)v$.

This shows that $v \propto w \imp (u\cdot v)w = (u \cdot w)v$. \qed }

\defn For any $n$, the norm-squared and norm are defined on $n$-tuples by
$$ \forall u\qquad \norm u^2 = \sum_{i=1}^n u_i^2, \qquad
\norm u = \sqrt{\sum_{i=1}^n u_i^2}. $$
The norm-squared is always defined. The norm is defined (and positive) for all
tuples apart from $\0$ if $\orf{}$ is Pythagorean (by theorem~0.26).

\theorem 0.51. If $\orf{}$ is an ordered field,

\item{(i)} $\forall u\ u \cdot u = \norm u^2 \ge 0$

\item{(ii)} $\forall u\ (\norm u^2 > 0 \iff \norm u^2 \apart 0 \iff u \apart
\0)$

\item{(iii)} $\forall u,v\ (\norm u^2 \apart \norm v^2 \imp u \apart v,-v)$

\item{(iv)} $\forall u,u',v\ (\norm u^2 < \norm v^2 \imp u \apart u' \OR
\norm{u'}^2 < \norm v^2)$

\item{(v)} $\forall u,v,v'\ (\norm u^2 < \norm v^2 \imp \norm u^2 < \norm{v'}^2
\OR v' \apart v)$

\item{(vi)} $\forall u,v\ (u\cdot v)^2 \le \norm u^2 \norm v^2$, with $\forall
u,v\ ((u\cdot v)^2 < \norm u^2 \norm v^2 \iff u \propapart v)$

\medskip\f
If the ordered field is Pythagorean then

\item{(ii$'$)} $\forall u\ (u \apart \0 \imp \norm u > 0)$

\item{(vi$'$)} $\forall u,v\!\apart\!\0\ -\norm u \norm v \le u\cdot v \le
\norm u \norm v$, with $\forall u,v\!\apart\!\0\ (-\norm u \norm v < u\cdot v <
\norm u \norm v \iff u \propapart v)$

\item{(vii$'$)} $\forall u,v\!\apart\!\0\ (\norm u < \norm v \iff \norm u^2 <
\norm v^2)$

\item{(viii$'$)} $\forall u,v\!\apart\!\0\ (u+v \apart \0 \imp (\norm{u+v} \le
\norm u + \norm v \and (\norm{u+v} < \norm u + \norm v \iff u \propapart v \OR
u\cdot v < 0)))$

\indentedlayout{

\skip\proof

\smallbreak

(i) is immediate.

\medbreak

(ii)

For any tuple $u$, since $\norm u^2 \ge 0$,
$$ \norm u^2 \apart 0 \iff \norm u^2 > 0 \iff \sum_i u_i^2 > 0 \iff \exists i\
u_i^2 > 0 \iff \exists i\ u_i \apart 0 \iff u \apart \0. $$

\smallbreak

(ii$'$) is immediate.

\medbreak

(iii)

Consider any tuples $u,v$ such that $\norm u^2 \apart \norm v^2$.

\ind Then $\sum_i u_i^2 \apart \sum_i v_i^2$,

\ind so choose $i$ such that $u_i^2 \apart v_i^2$;

\ind then $(u_i-v_i)(u_i+v_i) \apart 0$,

\ind so $u_i-v_i \apart 0$ and $u_i+v_i \apart 0$,

\ind so $u_i \apart v_i,-v_i$,

\ind so $u \apart v,-v$.

This shows that $\forall u,v\ (\norm u^2 \apart \norm v^2 \imp u \apart v,-v)$.

\medbreak

(iv)

Consider any tuples $u,u',v$ such that $\norm u^2 < \norm v^2$.

\ind Then $\sum_{i=1}^n u_i^2 < \norm v^2$,

\ind so $\sum_{i=1}^n u_i^2 < \sum_{i=1}^n u_i'^2 \OR \sum_{i=1}^n u_i'^2
< \norm v^2$,

\ind so $\exists i\ u_i^2 < u_i'^2 \OR \norm{u'}^2 < \norm v^2$,

\ind so $\exists i\ u_i \apart u_i' \OR \norm{u'}^2 < \norm v^2$,

\ind so $u \apart u' \OR \norm{u'}^2 < \norm v^2$.

This shows that $\forall u,u',v\ (\norm u^2 < \norm v^2 \imp u \apart u' \OR
\norm{u'}^2 < \norm v^2)$.

\medbreak

(v)

Consider any tuples $u,v,v'$ such that $\norm u^2 < \norm v^2$.

\ind Then $\norm u^2 < \sum_{i=1}^n v_i^2$,

\ind so $\norm u^2 < \sum_{i=1}^n v_i'^2 \OR
\sum_{i=1}^n v_i'^2 < \sum_{i=1}^n v_i^2$,

\ind so $\norm u^2 < \norm{v'}^2 \OR \exists i\ v_i'^2 < v_i^2$,

\ind so $\norm u^2 < \norm{v'}^2 \OR \exists i\ v'_i \apart v_i$,

\ind so $\norm u^2 < \norm{v'}^2 \OR v' \apart v$,

This shows that $\forall u,v,v'\ (\norm u^2 < \norm v^2 \imp \norm u^2 <
\norm{v'}^2 \OR v' \apart v)$.

\medbreak

(vi)

Consider any tuples $u,v$.

\ind Now,
$$\eqalign{
0 \le \tfrac12 \sum_{i,j} (u_iv_j-u_jv_i)^2
&= \tfrac12 \sum_{i,j} (u_i^2v_j^2 - 2u_iv_ju_jv_i + u_j^2v_i^2) \cr
&= \tfrac12 \sum_i u_i^2 \sum_j v_j^2 - \sum_i u_iv_i \sum_j v_ju_j +
\tfrac12 \sum_j u_j^2 \sum_i v_i^2 \cr
&= \tfrac12\norm u^2\norm v^2 - (u\cdot v)^2 +
\tfrac12 \norm u^2 \norm v^2
%\cr&
= \norm u^2\norm v^2 - (u\cdot v)^2
}$$

\ind so $(u\cdot v)^2 \le \norm u^2 \norm v^2$.

\ind Also $(u\cdot v)^2 < \norm u^2 \norm v^2 \iff \exists i,j\
(u_iv_j-u_jv_i)^2 > 0 \iff \exists i,j\ u_iv_j \apart u_jv_i \iff u \propapart
v$.

This shows that $\forall u,v\ (u\cdot v)^2 \le \norm u^2 \norm v^2$ and $\forall
u,v\ ((u\cdot v)^2 < \norm u^2 \norm v^2 \iff u \propapart v)$.

\medbreak

(vi$'$) follows immediately from (vi).

\medbreak

(vii$'$) is immediate.

\medbreak

(viii$'$)

Consider any tuples $u,v \apart \0$ such that $u+v \apart \0$.

\ind Part~(vi$'$) gives $u\cdot v \le \norm u \norm v$,

\ind so $\norm{u+v}^2 = \norm u^2 + 2u\cdot v + \norm v^2 \le \norm u^2 +
2\norm u\norm v + \norm v^2 = (\norm u+\norm v)^2$,

\ind so $\norm{u+v} \le \norm u+\norm v$.

\ind Moreover $\norm{u+v} < \norm u+\norm v \iff
\norm{u+v}^2 < (\norm u + \norm v)^2 \iff u\cdot v < \norm u\norm v$.~(1)

\ind Suppose $\norm{u+v} < \norm u + \norm v$.

\iind By (1), $u\cdot v < \norm u\norm v$.

\iind Now, $\norm u, \norm v > 0$,

\iind so $-\norm u\norm v < 0$,

\iind so $-\norm u\norm v < u\cdot v \OR u \cdot v < 0$,

\iind so by part~(vi$'$) $u \propapart v \OR u \cdot v < 0$.

\ind This shows that $\norm{u+v} < \norm u + \norm v \imp
u \propapart v \OR u \cdot v < 0$.

\ind Conversely suppose $u \propapart v \OR u \cdot v < 0$.

\iind By part~(vi$'$), $u \propapart v \imp u\cdot v < \norm u\norm v$.

\iind Also, $u \cdot v < 0 \imp u\cdot v < \norm u\norm v$.

\iind So in both cases $u\cdot v < \norm u\norm v$,

\iind so by (1) $\norm{u+v} < \norm u+\norm v$.

\ind This shows that $u \propapart v \OR u \cdot v < 0 \imp
\norm{u+v} < \norm u+\norm v$.

\ind Thus $\norm{u+v} < \norm u + \norm v \iff u \propapart v \OR u\cdot v < 0$.

This shows that $\forall u,v\!\apart\!\0\ (u+v \apart \0 \imp (\norm{u+v} \le
\norm u + \norm v \and (\norm{u+v} < \norm u + \norm v \iff u \propapart v \OR
u\cdot v < 0)))$. \qed}

\defn A sequence $(u_1,\ldots u_k)$ of tuples is \i{linearly independent}
(\i{l.i.}) iff
$$ \forall c_1,\ldots c_k:\R\ (c_1;\cdots;c_k \apart 0 \imp
c_1u_1 + \cdots + c_ku_k \apart \0) $$ and is \i{spanning}, or \i{spans},
iff
$$ \forall v\ \exists c_1,\ldots c_k:\R\ v = c_1u_1+\cdots+c_ku_k. $$

\theorem 0.52.

\item{(i)} If $(u_1,\ldots u_k)$ is linearly independent then $u_1,\ldots
u_k \apart \0$.

\item{(ii)} $\forall u,v\ ((u,v) \linind \iff u \propapart v)$

\indentedlayout{

\proof

(i)

Consider any linearly independent sequence $(u_1,\ldots u_k)$.

\ind Consider any $r:\set{1,\ldots k}$.

\iind Taking $c_r = 1$ and $c_s = 0$ for all other $s$ gives
$u_r = c_1u_1 + \cdots + c_ku_k \apart \0$.

\ind This shows that $u_1,\ldots u_k \apart \0$.

This proves part~(i).

\medbreak

(ii)

Consider any tuples $u,v$.

\ind Suppose $(u,v)$ is linearly independent.

\iind By part~(iii) $u,v \apart \0$,

\iind so choose $i,j$ such that $u_i,v_j \apart 0$.

\iind By theorem~0.43(v) $u_j,v_i \apart 0 \OR u_i\inv u_j v_j\inv v_i \apart
1$.

\iind If $u_i\inv u_j v_j\inv v_i \apart 1$ then $u \propapart v$.

\iind Suppose $u_j,v_i \apart 0$.

\iiind Choose $c_1 \equiv u_i\inv \apart 0$ and $c_2 \equiv -v_i\inv \apart 0$.

\iiind Then by linear independence $c_1u + c_2v \apart \0$,

\iiind so choose $k$ such that $c_1u_k + c_2v_k \apart 0$.

\iiind Thus $0 \apart c_1u_k + c_2v_k = u_i\inv u_k - v_i\inv v_k$,

\iiind so $u_k \apart u_i v_i\inv v_k$,

\iiind so $u \propapart v$.

\iind This shows that $u_j,v_i \apart 0 \imp u \propapart v$.

\iind Thus in both cases $u \propapart v$.

\ind This shows that $(u,v) \linind \imp u \propapart v$.

\ind Conversely suppose $u \propapart v$.

\iind Choose $i,j$ such that $u_i,v_j \apart 0$ and $u_i\inv u_j v_j\inv v_i
\apart 1$.

\iind Consider any $c_1,c_2:\R$ such that $c_1;c_2 \apart 0$.

\iiind Suppose $c_1 \apart 0$.

\iiiind Now $u_j v_j\inv v_i u_i\inv \apart 1$,

\iiiind so $u_j v_j\inv v_i u_i\inv \apart -c_1\inv c_2 v_i u_i\inv \OR
-c_1\inv c_2 v_i u_i\inv \apart 1$.

\iiiind Suppose $u_j v_j\inv v_i u_i\inv \apart -c_1\inv c_2 v_i u_i\inv$.

\iiiiind Then $u_j v_j\inv \apart -c_1\inv c_2$,

\iiiiind so $c_1 u_j \apart -c_2 v_j$,

\iiiiind so $c_1u_j+c_2v_j \apart 0$,

\iiiiind so $c_1u+c_2v \apart \0$.

\iiiind This shows that $u_j v_j\inv v_i u_i\inv \apart -c_1\inv c_2 v_i u_i\inv
\imp c_1u+c_2v \apart \0$.

\iiiind Suppose $-c_1\inv c_2 v_i u_i\inv \apart 1$.

\iiiiind Then $-c_2 v_i \apart c_1 u_i$,

\iiiiind so $c_1u_i+c_2v_i \apart 0$,

\iiiiind so $c_1u+c_2v \apart \0$.

\iiiind This shows that $-c_1\inv c_2 v_i u_i\inv \apart 1 \imp
c_1u+c_2v \apart \0$.

\iiiind Thus in either case $c_1u+c_2v \apart \0$.

\iiind This shows that $c_1 \apart 0 \imp c_1u+c_2v \apart \0$.

\iiind Similarly $c_2 \apart 0 \imp c_1u+c_2v \apart \0$.

\iiind Thus in either case $c_1u+c_2v \apart \0$.

\iind This shows that $\forall c_1,c_2:\R\ (c_1;c_2 \apart 0 \imp
c_1u+c_2v \apart \0)$,

\iind i.e., $(u,v)$ is linearly independent.

\ind This shows that $u \propapart v \imp (u,v) \linind$.

This shows that $\forall u,v\ ((u,v) \linind \iff u \propapart v)$. \qed }

\bigbreak\f
From now on in this section we restrict attention to triples, i.e., tuples of
length 3.

\theorem 0.53. For triples,

\item{(i)} $\forall u,v\ (u \propapart v \imp \exists z\!\apart\!\0\ u\cdot
z,\, v\cdot z = 0)$

\item{(ii)} $\forall z\!\apart\!\0\ \exists u,v\ (u \propapart v \and u\cdot z,
v\cdot z = 0)$

\item{(iii)} $\forall u,v,z\ (u \propapart v \and z \apart \0 \and u\cdot
z,v\cdot z = 0 \imp \forall w\ (w \cdot z = 0 \iff \exists a,b:\R\ w = au+bv))$

\item{(iv)} $\forall u,v,w,z\ (u \propapart v \and w \propfromapart z \and u
\cdot w, v \cdot w = 0 \imp u \cdot z;\, v \cdot z \apart 0)$

\item{(v)} $\forall u,v,w,z\ (u \propapart v \and w \propfromapart z \imp u
\cdot w;\, v \cdot w;\, u \cdot z;\, v \cdot z \apart 0)$

\indentedlayout{

\proof

(i)

Consider any triples $u,v$ such that $u \propapart v$.

\ind Choose $i,j$ such that $u_i,v_j \apart 0$ and $u_i\inv u_j v_j\inv v_i
\apart 1$.

\ind Then $i \ne j$ and $u_j v_j\inv v_i \apart u_i$,

\ind so by theorem~0.43(vi) $v_i u_i\inv u_j \apart v_j$.

\ind Choose $k$ as the other index ($k = 6-i-j$).

\ind Define a triple $z$ by
$$\eqalign{
z_i &\equiv -(u_i - u_j v_j\inv v_i)\inv u_k
+ u_i\inv u_j (v_j - v_i u_i\inv u_j)\inv v_k \cr
z_j &\equiv v_j\inv v_i (u_i - u_j v_j\inv v_i)\inv u_k
- (v_j - v_i u_i\inv u_j)\inv v_k \cr
z_k &\equiv 1.
}$$

\ind Then $z \apart \0$

\ind and $u \cdot z = -(u_i - u_j v_j\inv v_j) (u_i - u_j v_j\inv v_i)\inv u_k
+ (u_j - u_j)(v_j - v_i u_i\inv u_j)\inv v_k + u_k = 0$

\ind and $v \cdot z = (-v_i + v_i) (u_i - u_j v_j\inv v_i)\inv u_k
- (v_j- v_i u_i\inv u_j)(v_j - v_i u_i\inv u_j)\inv v_k + v_k = 0$.

\ind Thus $\exists z\!\apart\!\0\ u \cdot z, v\cdot z = 0$.

This shows that $\forall u,v\ (u \propapart v \imp \exists z\!\apart\!\0\ u
\cdot z, v\cdot z = 0)$.

\medbreak

(ii)

Consider any triple $z \apart \0$.

\ind Choose $i$ such that $z_i \apart 0$.

\ind Choose $j,k$ as the other two indices.

\ind Choose $u$ by $u_i \equiv -z_j z_i\inv$, $u_j \equiv 1$, $u_k \equiv 0$,

\ind and choose $v$ by $v_i \equiv -z_k z_i\inv$, $v_j \equiv 0$, $v_k \equiv
1$.

\ind Then $u\cdot z, v\cdot z = 0$.

\ind Also $u_j\inv u_k v_k\inv v_j = 0 \apart 1$,

\ind so $u \propapart v$.

\ind Thus $\exists u,v\ (u \propapart v \and u\cdot z, v\cdot z = 0)$.

This shows that $\forall z\!\apart\!\0\ \exists u,v\ (u \propapart v \and u\cdot
z, v\cdot z = 0)$.

\medbreak

(iii)

Consider any triples $u,v,z$ such that $u \propapart v$ and $z \apart \0$ and
$u\cdot z,v\cdot z = 0$.

\ind Choose $i,j$ such that $u_i,v_j \apart 0$ and $u_i\inv u_j v_j\inv v_i
\apart 1$.

\ind Then $u_j v_j\inv v_i \apart u_i$ and $v_j\inv v_i u_i\inv u_j \apart 1$
and $v_i u_i\inv u_j \apart v_j$.

\ind Now $i \ne j$, so choose $k$ as the other index ($k = 6-i-j$).

\ind Then $u_i z_i + u_j z_j + u_k z_k = 0$ and $v_i z_i + v_j z_j + v_k z_k =
0$,

\ind so $v_i z_i + v_i u_i\inv u_j z_j + v_i u_i\inv u_k z_k = 0$,

\ind so $(v_j - v_i u_i\inv u_j) z_j + (v_k - v_i u_i\inv u_k) z_k = 0$,

\ind so $z_j = -(v_j - v_i u_i\inv u_j)\inv (v_k - v_i u_i\inv u_k)z_k$,

\ind so $z_j \apart 0 \imp z_k \apart 0$.

\ind Similarly $u_j v_j\inv v_i z_i + u_j z_j + u_j v_j\inv v_k z_k = 0$,

\ind so $(u_i - u_j v_j\inv v_i)z_i + (u_k -u_j v_j\inv v_k)z_k = 0$,

\ind so $z_i = -(u_i - u_j v_j\inv v_i)\inv (u_k -u_j v_j\inv v_k)z_k$,

\ind so $z_i \apart 0 \imp z_k \apart 0$.

\ind Since $z \apart \0$ we have $z_i;z_j;z_k \apart 0$, so in each case $z_k
\apart 0$.

\ind Consider any triple $w$.

\iind Suppose $\exists a,b:\R\ w = au+bv$.

\iiind Choose such $a,b$.

\iiind Then $w \cdot z = a(u\cdot z) + b(v\cdot z) = 0$.

\iind This shows that $\exists a,b:\R\ w = au+bv \imp w \cdot z = 0$.

\iind Conversely suppose $w \cdot z = 0$.

\iiind We have $v_i u_i\inv u_j v_j\inv \apart 1$,

\iiind so by theorem~0.24 choose $a,b:\R$ such that $au_i+bv_i=w_i$ and
$au_j+bv_j=w_j$.

\iiind Since $w \cdot z,u \cdot z,v \cdot z = 0$ we also have
$$\eqalign{
w_k z_k &= -(w_i z_i + w_j z_j) \cr
&= - (au_iz_i + bv_iz_i + au_jz_j + bv_jz_j) \cr
&= - a(u_iz_i + u_jz_j) - b(v_iz_i + v_jz_j) \cr
&= au_kz_k + bv_kz_k,
}$$

\iiind so $w_k = au_k + bv_k$.

\iiind Thus $w = au + bv$,

\iiind so $\exists a,b:\R\ w = au+bv$.

\iind This shows that $w \cdot z = 0 \imp \exists a,b:\R\ w = au+bv$.

\ind This shows that $\forall w\ (w \cdot z = 0 \iff \exists a,b:\R\ w =
au+bv)$.

This shows that $\forall u,v,z\ (u \propapart v \and z \apart \0 \and u\cdot
z,v\cdot z = 0 \imp \forall w\ (w \cdot z = 0 \iff \exists a,b:\R\ w = au+bv))$.

\medbreak

(iv)

Consider any triples $u,v,w,z$ such that $u \propapart v$ and $w \propfromapart
z$ and $u \cdot w, v \cdot w = 0$.

\ind By theorem~0.43(ii) (reversed) $w \apart \0$.

\ind Since $w \propfromapart z$, by theorem~0.49(v) (reversed) choose a
triple $u'$ such that $u' \cdot w = 0$ and $u' \cdot z \apart 0$.

\ind Then by part~(iii) choose $a,b:\R$ such that $u' = au+bv$.

\ind Hence $a(u \cdot z) + b(v \cdot z) = u' \cdot z \apart 0$,

\ind so $a(u \cdot z);\, b(v \cdot z) \apart 0$,

\ind so $u \cdot z;\, v \cdot z \apart 0$.

This shows that $\forall u,v,w,z\ (u \propapart v \and w \propfromapart z \and u
\cdot w, v \cdot w = 0 \imp u \cdot z;\, v \cdot z \apart 0)$.

\medbreak

(v)

Consider any triples $u,v,w,z$ such that $u \propapart v$ and $w \propfromapart
z$.

\ind By part~(i) choose a triple $z' \apart \0$ such that $u \cdot z', v \cdot
z' = 0$.

\ind Since $w \propfromapart z$ theorem~0.44(c$'$) (reversed) gives $w
\propfromapart z' \OR z' \propfromapart z$.

\ind If $w \propfromapart z'$ then part~(iv) gives $u \cdot w;\, v \cdot w
\apart 0$.

\ind If $z' \propfromapart z$ then part~(iv) gives $u \cdot z;\, v \cdot z
\apart 0$.

\ind Thus $u \cdot w;\, v \cdot w;\, u \cdot z;\, v \cdot z \apart 0$.

This shows that $\forall u,v,w,z\ (u \propapart v \and w \propfromapart z \imp u
\cdot w;\, v \cdot w;\, u \cdot z;\, v \cdot z \apart 0)$. \qed }

\theorem 0.54. For triples,

\item{(i)} $\forall u,v,w\ ((u,v,w) \spans \imp u,v,w \apart \0)$

\item{(ii)} $\forall u,v,w\ ((u,v,w) \spans \imp u \propapart v \and u
\propapart w \and v \propapart w)$

\item{(iii)} $\forall u,v,w\ ((u,v,w) \spans \iff \forall z\!\apart\!\0\ u\cdot
z;\, v \cdot z;\, w\cdot z \apart 0)$

\item{(iv)} $\forall u,v,z\ (u \propapart v \and z \apart \0 \and u\cdot z,
v\cdot z = 0 \imp \forall w\ (w \cdot z \apart 0 \iff (u,v,w) \spans))$

\item{(v)} $\forall u,v,w\ ((u,v,w) \spans \iff (u,v,w) \linind)$

\indentedlayout{

\proof

(i,ii,iii)

I shall show

\ind (1) $\forall u,v,w\ ((u,v,w) \spans \imp \forall z\!\apart\!\0\ u\cdot z;\,
v \cdot z;\, w\cdot z \apart 0)$,

\ind (2) $\forall u,v,w\ (\forall z\!\apart\!\0\ u\cdot z;\, v \cdot z;\, w\cdot
z \apart 0 \imp u,v,w \apart \0 \and u \propapart v \and u \propapart w \and v
\propapart w)$,

\ind (3) $\forall u,v,w\ (\forall z\!\apart\!\0\ u\cdot z;\, v \cdot z;\, w\cdot
z \apart 0 \imp (u,v,w) \spans)$.

These imply parts~(i,ii,iii).

\smallbreak

Consider any triples $u,v,w$ such that $(u,v,w)$ spans.

\ind Consider any triple $z \apart \0$.

\iind Choose $c_1,c_2,c_3:\R$ such that $z = c_1u+c_2v+c_3w$.

\iind Then $c_1(u\cdot z)+c_2(v\cdot z)+c_3(w\cdot z) = z \cdot z > 0$,

\iind so $c_1(u\cdot z);c_2(v\cdot z);c_3(w\cdot z) \apart 0$,

\iind so $u\cdot z;v\cdot z;w\cdot z \apart 0$.

\ind This shows that $\forall z\!\apart\!\0\ u\cdot z;v\cdot z;w\cdot z \apart
0$.

This shows that $\forall u,v,w\ ((u,v,w) \spans \imp \forall z\!\apart\!\0\
u\cdot z;v\cdot z;w\cdot z \apart 0)$.~(1)

\smallbreak

Consider any triples $u,v,w$ such that $\forall z\!\apart\!\0\ u\cdot z;\, v
\cdot z;\, w\cdot z \apart 0$.

\ind Choose an arbitrary $z \apart \0$.

\ind Then by hypothesis $u \cdot z;\ v \cdot z;\ w \cdot z \apart 0$,

\ind so by theorem~0.48(v) $u;v;w \apart \0$.

\ind Suppose $u \apart \0$.

\iind By theorem~0.48(x) choose a triple $z'\apart\0$ such that $u \cdot z' =
0$.

\iind Then by hypothesis $v \cdot z';\, w \cdot z' \apart 0$.

\iind Suppose $v \cdot z' \apart 0$.

\iiind Then $v \apart \0$ and by theorem~0.49(v) $u \propapart v$,

\iiind so by theorem~0.53(i) choose $z'' \apart \0$ such that $u \cdot z'',\,
v\cdot z'' = 0$.

\iiind By hypothesis this implies $w \cdot z'' \apart 0$,

\iiind so $w \apart \0$ and by theorem~0.49(v) $u,v \propapart w$.

\iind This shows that $v \cdot z' \apart 0 \imp v,w \apart \0 \and u \propapart
v \and u \propapart w \and v \propapart w$.

\iind The same conclusion follows in the other case, $w \cdot z' \apart 0$.

\iind Thus in both cases $v,w \apart \0 \and u \propapart v \and u \propapart w
\and v \propapart w$.

\ind This shows that $u \apart \0 \imp v,w \apart \0 \and u \propapart v \and u
\propapart w \and v \propapart w$.

\ind Similarly $v \apart \0 \imp u,w \apart \0 \and u \propapart v \and u
\propapart w \and v \propapart w$

\ind and $w \apart \0 \imp u,v \apart \0 \and u \propapart v \and u \propapart
w \and v \propapart w$.

\ind Thus in all three cases $u,v,w \apart \0 \and u \propapart v \and u
\propapart w \and v \propapart w$.

This shows that $\forall u,v,w\ (\forall z\!\apart\!\0\ u\cdot z;\, v \cdot z;\,
w\cdot z \apart 0 \imp u,v,w \apart \0 \and u \propapart v \and u \propapart w
\and v \propapart w)$.~(2)

\smallbreak

Consider any triples $u,v,w$ such that $\forall z\!\apart\!\0\ u\cdot z;\, v
\cdot z;\, w\cdot z \apart 0$.

\ind By (2) this implies $u \propapart v$,

\ind so by theorem~0.53(i) choose $z \apart \0$ such that $u\cdot z,v\cdot z =
0$.

\ind Then by hypothesis this implies $w\cdot z \apart 0$.

\ind Consider any triple $u^*$.

\iind Choose $c_3 \equiv (u^*\cdot z)/(w\cdot z)$ and $u' \equiv u^*-c_3w$.

\iind Then $u'\cdot z = u^*\cdot z - c_3(w\cdot z) = 0$,

\iind so by theorem~0.53(iii) choose $c_1,c_2:\R$ such that $u' = c_1u+c_2v$.

\iind Then $u^* = c_1u+c_2v+c_3w$.

\iind Thus $\exists c_1,c_2,c_3:\R\ u^* = c_1u+c_2v+c_3w$.

\ind This shows that $\forall u^*\ \exists c_1,c_2,c_3:\R\ u^* =
c_1u+c_2v+c_3w$, i.e., $(u,v,w)$ spans.

This shows that $\forall u,v,w\ (\forall z\!\apart\!\0\ u\cdot z;\, v \cdot z;\,
w\cdot z \apart 0 \imp (u,v,w) \spans)$.~(3)

These give parts~(i,ii,iii) as promised.

\medbreak

(iv)

Consider any triples $u,v,z$ such that $u \propapart v$ and $z \apart \0$ and
$u\cdot z,v\cdot z = 0$.

\ind By theorem~0.43(ii) $u,v \apart \0$.

\ind Consider any triple $w$.

\iind Suppose $w \cdot z \apart 0$.

\iiind Then by theorem~0.49(v) $w \propapart u$,

\iiind so by theorem~0.53(i) choose $z^* \apart \0$ such that $u \cdot z^*, w
\cdot z^* = 0$.

\iiind Then by theorem~0.49(iv) (reversed) $z^* \propfromapart z$.

\iiind Consider any triple $z' \apart 0$.

\iiiind By theorem~0.44(c$'$) (reversed) $z^* \propfromapart z' \OR z'
\propfromapart z$.

\iiiind If $z^* \propfromapart z'$ then by theorem~0.53(iv) $u \cdot z';\, w
\cdot z' \apart 0$.

\iiiind If $z' \propfromapart z$ then by theorem~0.53(iv) $u \cdot z';\, v
\cdot z' \apart 0$.

\iiiind Thus in either case $u\cdot z';\, v\cdot z';\, w\cdot z' \apart 0$.

\iiind This shows that $\forall z' \!\apart\!\0\ u\cdot z';\, v\cdot z' ;\,
w\cdot z' \apart 0$,

\iiind so by part~(iii) $(u,v,w)$ is spans.

\iind This shows that $w \cdot z \apart 0 \imp (u,v,w) \spans$.

\iind Conversely suppose $(u,v,w)$ spans.

\iiind Then by part~(iii) $u\cdot z;\, v\cdot z;\, w\cdot z \apart 0$,

\iiind but $u \cdot z, v\cdot z = 0$,

\iiind so in fact $w \cdot z \apart 0$.

\iind This shows that $(u,v,w) \spans \imp w \cdot z \apart 0$.

\ind This shows that $\forall w\ (w \cdot z \apart 0 \iff (u,v,w) \spans)$.

This shows that $\forall u,v,z\ (u \propapart v \and z \apart \0 \and u\cdot z,
v\cdot z = 0 \imp \forall w\ (w \cdot z \apart 0 \iff (u,v,w) \spans))$.

\medbreak

(v)

Consider any triples $u,v,w$.

\ind Suppose $(u,v,w)$ spans.

\iind Consider any $c_1,c_2,c_3:\R$ such that $c_1;c_2;c_3 \apart 0$.

\iiind Suppose $c_1 \apart 0$.

\iiiind By part~(ii) $v \propapart w$,

\iiiind so by theorem~0.53(i) choose $z \apart \0$ such that $v\cdot z, w\cdot
z = 0$.

\iiiind Then by part~(iii) $u\cdot z \apart 0$,

\iiiind so $(c_1u+c_2v+c_3w)\cdot z = c_1(u\cdot z) + c_2(v\cdot z) +
c_3(w\cdot z) \apart 0$,

\iiiind so by theorem~0.42(iii) $c_1u+c_2v+c_3w \apart \0$.

\iiind This shows that $c_1 \apart 0 \imp c_1u+c_2v+c_3w \apart \0$.

\iiind Similarly $c_2 \apart 0 \imp c_1u+c_2v+c_3w \apart \0$ and
$c_3 \apart 0 \imp c_1u+c_2v+c_3w \apart \0$.

\iiind Thus in all three cases $c_1u+c_2v+c_3w \apart \0$.

\iind This shows that $\forall c_1,c_2,c_3:\R\ (c_1;c_2;c_3 \apart 0 \imp
c_1u+c_2v+c_3w \apart \0)$,

\iind i.e., $(u,v,w)$ is linearly independent.

\ind This shows that $(u,v,w) \spans \imp (u,v,w) \linind$.

\ind Conversely suppose $(u,v,w)$ is linearly independent.

\iind It immediately follows that $(u,v)$ is linearly independent,

\iind so by theorem~0.52(ii) $u \propapart v$,

\iind so by theorem~0.53(i) choose $z \apart \0$ such that $u\cdot z, v\cdot z
= 0$.

\iind Define $c \equiv w \cdot z / \norm z^2$ and $w' \equiv w - cz$.

\iind Then $w'\cdot z = w\cdot z - c z\cdot z = 0$,

\iind so by theorem~0.53(iii) choose $a,b:\R$ such that $w' = au+bv$.

\iind Then by linear independence $cz = -au-bv+w \apart \0$,

\iind so by theorem~0.42(iii) $c \apart 0$,

\iind so $w\cdot z \apart 0$,

\iind so by part~(iv) $(u,v,w)$ spans.

\ind This shows that $(u,v,w) \linind \imp (u,v,w) \spans$.

This shows that $\forall u,v,w\ ((u,v,w) \spans \iff (u,v,w) \linind)$. \qed }

\medskip\f
So far we have considered an arbitrary substantial ordered division algebra
$\orf{}$. If it is an ordered field we shall define a vector product as follows.

\defn The \i{vector product} $u \times v$ of two triples $u,v$ is defined by
$$ \forall i:\{1,2,3\}\ \ (u \times v)_i = \sum_{j,k} \epsilon_{ijk} u_j
v_k $$
where $\epsilon$ is the antisymmetric tensor with $\epsilon_{123}=1$.

\theorem 0.55. If $\orf{}$ is an ordered field then

\item{(i)} the vector product is bilinear and antisymmetric

\item{(ii)} $\forall u,v\ (u \times v \apart \0 \iff u \propapart v)$

\item{(iii)} $\forall u,v\ (u \times v = \0 \iff u \propto v)$

\item{(iv)} $\forall u,v\ (u \times v \apart \0 \imp u,v \apart \0)$

\item{(v)} $\forall u,v,w\ u \cdot (v \times w) = v \cdot (w \times u) = w \cdot
(u \times v)$

\item{(vi)} $\forall u,v\ u \cdot (u \times v) = 0$ and
$\forall u,v\ v \cdot (u \times v) = 0$

\item{(vii)} $\forall u,v,w\
(u \times v) \times w = (u \cdot w)v - (v \cdot w)u$

\item{(viii)} $\forall u,v,w\ (u \times v \propapart w \imp u \cdot w \apart 0
\OR v \cdot w \apart 0)$

\item{(ix)} $\forall u,v\ (u \cdot w = 0 \and v \cdot w = 0 \imp
u \times v \propto w)$

\item{(x)} $\forall u,v\ (u \cdot v)^2 + \norm{u \times v}^2 = \norm u^2 \norm
v^2$

\indentedlayout{

\skip\proof In this proof the indices $i,j,k,l,m$ range over $\{1,2,3\}$.

\smallskip
(i) is immediate.

\smallbreak
(ii)

For any triples $u,v$,
$$\eqqalign\quad{
u \times v \apart \0
&\iff \exists i\ (u \times v)_i \apart 0
\iff \exists j,k\ u_jv_k \apart u_kv_j &\cr
&\iff u \propapart v &\text{by theorem~0.46(i).}\cr
}$$

\medbreak

(iii) follows directly from (ii).

\smallbreak

(iv) follows from (ii) and theorem~0.43(ii).

\smallbreak

(v)

Consider any triples $u,v,w$.

\ind Then $u \cdot (v \times w) = \sum_i u_i (v \times w)_i
= \sum_{ijk} \epsilon_{ijk} u_i v_j w_k = \sum_{ijk} \epsilon_{jki} v_j w_k u_i
= \sum_j v_j (w \times u)_j = v \cdot (w \times u)$,

\ind and similarly $v \cdot (w \times u) = w \cdot (u \times v)$.

This shows that $\forall u,v,w\ u \cdot (v \times w) = v \cdot (w \times u) = w
\cdot (u \times v)$.

\medbreak

(vi)

For any $u,v$, by parts~(v) and (i), $u \cdot (u \times v) = v \cdot (u \times
u) = 0$ and $v \cdot (u \times v) = u \cdot (v \times v) = 0$.

\medbreak

(vii)

For any triples $u,v,w$, and any $i$,
$$\eqalign{
((u \times v) \times w)_i
&= \sum_{j,k} \epsilon_{ijk} (u\times v)_j w_k
= \sum_{j,k,l,m} \epsilon_{ijk} \epsilon_{jlm} u_l v_m w_k
\cr&
= \sum_{k,l,m} (\delta^k_l\delta^i_m-\delta^k_m\delta^i_l) u_l v_m w_k
= \sum_k u_k v_i w_k - u_i v_k w_k
\cr&
= ((u \cdot w)v - (v \cdot w)u)_i.
}$$

This shows that $\forall u,v,w\ (u \times v) \times w = (u \cdot w)v - (v \cdot
w)u$.

\medbreak

(viii)

Consider any triples $u,v,w$ such that $u \times v \propapart w$.

\ind Then by part~(ii) $(u \times v) \times w \propapart \0$,

\ind so by part~(vii) $(u \cdot w)v - (v \cdot w)u \apart \0$,

\ind so $(u \cdot w)v \apart (v \cdot w)u$,

\ind so by theorem~0.41 $(u \cdot w)v \apart \0 \OR \0 \apart (v \cdot w)u$,

\ind so by theorem~0.42(iii) $u \cdot w \apart 0 \OR v \cdot w \apart 0$.

This shows that $\forall u,v,w\ (u \times v \propapart w \imp u \cdot w \apart 0
\OR v \cdot w \apart 0)$.

\medbreak
(ix) is the contrapositive of (viii).

\medbreak
(x)

Consider any triples $u,v,w$.

\ind Then
$$\eqqalign\quad{
\norm{u \times v}^2
&= (u \times v)\cdot(u \times v) &\cr
&= v \cdot ((u \times v) \times u) &\text{by part~(v)}\cr
&= v \cdot ((u \cdot u)v-(v\cdot u)u) &\text{by part~(vii)}\cr
&= (u \cdot u)(v \cdot v) - (v \cdot u)(v \cdot u) &\cr
&= \norm u^2 \norm v^2 - (u \cdot v)^2 &\cr
}$$

\ind so $(u \cdot v)^2 + \norm{u \times v}^2 = \norm u^2 \norm v^2$.

This shows that $\forall u,v,w\ (u \cdot v)^2 + \norm{u \times v}^2 = \norm u^2
\norm v^2$. \qed }

\subhead{0.22. Triple models of geometry}
This section constructs an analytic model of geometry, called a \i{triple
model}, based on a given substantial ordered division algebra or field, $\Cal
R$.

We shall define a sharp set $\P_0$ of points, a sharp set $\L_0$ of lines, a
sharp set $\Pl_0$ of planes, an incidence relation $\out_0$ between points and
lines or planes, a \ic{betweenness} relation $\B_0$ between points, and a length
comparison relation $\shorter_0$ on line segments.

Then for any substantial ordered division algebra $\Cal R$ we define $\IG(\Cal
R)\equiv\igeom{_0}$, a \i{triple model of incidence geometry}, and $\IOG(\Cal
R)\equiv\iogeom{_0}$, a \i{triple model of incidence-order geometry}.

For any substantial Pythagorean ordered field $\Cal R$ we define $\IOCG(\Cal
R)\equiv\iocgeom{_0}$, a \i{triple model of incidence-order-congruence
geometry}.

All three are said to be \i{based on} $\Cal R$.

If $\Cal R$ is the ordered field of real numbers, then $\IG(\Cal R)$, $\IOG(\Cal
R)$ and $\IOCG(\Cal R)$ are called \i{standard} triple models.

In the following, assume $\Cal R \equiv \orf{}$ is an arbitrary substantial
ordered division algebra unless stated otherwise.

\subsubhead{Points, lines and planes}

\defn (Points) $\P_0 \equiv (\R^3,=,\apart)$, the sharp set of triples of
elements of $\R$, with $=$ and $\apart$ defined as for tuples generally.

\medskip\f
In this section \ic{point} will mean an element of $\P_0$ and the variables
$a$,$b$,$c$,$d$,$e$,$f$ will range over elements of $\P_0$.

\defn (Lines) $\L_0$ is the sharp set of pairs $(a,b)$ of separate points, with
$$\eqalign{
(a,b) &= (c,d) \ \iff\ b-a \propto d-c \ \and\ b-a \propto c-a \cr
(a,b) &\apart (c,d) \ \iff\ b-a \propapart d-c \OR b-a \propapart c-a
}$$

\medskip\f
In this section \ic{line} will mean an element of $\L_0$ and the variables
$l$,$m$,$n$ will range over elements of $\L_0$.

\theorem 0.56. $\L_0$ is a sharp set.

\indentedlayout{

\proof We check the required conditions for a sharp set.

\smallskip

\under{$\forall(a,b):\L_0\ (a,b)=(a,b)$}

For any line $(a,b)$,

\ind $b-a \propto b-a$ and $b-a \propto \0 = a-a$,

\ind so $(a,b)=(a,b)$.

This shows that $\forall(a,b):\L_0\ (a,b)=(a,b)$.

\medbreak

\under{$\forall(a,b),(c,d):\L_0\ ((a,b) \apart (c,d) \imp (c,d) \apart
(a,b))$}

Consider any lines $(a,b),(c,d)$ such that $(a,b) \apart (c,d)$.

\ind Then $b-a \propapart d-c \OR b-a \propapart c-a$.

\ind By theorem~0.44(c$'$) $b-a \propapart c-a \imp b-a \propapart d-c \OR
d-c \propapart c-a$.

\ind So, using theorem~0.45(iii), $b-a \propapart d-c \OR d-c \propapart a-c$,

\ind so by theorem~0.44(b) $d-c \propapart b-a \OR d-c \propapart a-c$,

\ind i.e., $(c,d) \apart (a,b)$.

This shows that $\forall(a,b),(c,d):\L_0\ ((a,b) \apart (c,d) \imp (c,d) \apart
(a,b))$.

\medbreak

\under{$\forall(a,b),(c,d),(e,f):\L_0\ ((a,b) \apart (e,f) \imp (a,b) \apart
(c,d) \OR (c,d) \apart (e,f))$}

Consider any lines $(a,b),(c,d),(e,f)$ such that $(a,b) \apart (e,f)$.

\ind Then $b-a \propapart f-e \OR b-a \propapart e-a$.

\ind Applying theorem~0.44(c$'$) to the first disjunct and theorem~0.45(i) to
the second disjunct, this implies \newline $(b-a \propapart d-c \OR d-c
\propapart f-e) \OR (b-a \propapart e-c \OR b-a \propapart c-a)$,

\ind and hence, applying theorem~0.44(c$'$) to $b-a \propapart e-c$, \newline
$b-a \propapart d-c \OR d-c \propapart f-e \OR b-a \propapart d-c \OR d-c
\propapart e-c \OR b-a \propapart c-a$.

\ind Simplifying and reordering gives \newline
$b-a \propapart d-c \OR b-a \propapart c-a \OR d-c \propapart f-e \OR d-c
\propapart e-c$,

\ind which means $(a,b) \apart (c,d) \OR (c,d) \apart (e,f)$.

This shows that $\forall(a,b),(c,d),(e,f):\L_0\ ((a,b) \apart (e,f) \imp (a,b)
\apart (c,d) \OR (c,d) \apart (e,f))$.

\medbreak

\under{$\forall(a,b),(c,d):\L_0\ ((a,b) = (c,d) \iff \NOT\,(a,b) \apart
(c,d))$}

This is immediate since $\propto$ is the negation of $\propapart$
(theorem~0.43(iv)). \qed }

\defn (Planes) $\Pl_0$ is the sharp set of quadruples $P$ of elements of $\R$
such that $P_1;P_2;P_3 \apart 0$, with $=$ defined as $\propfrom$ and $\apart$
defined as $\propfromapart$.

\medskip\f
In this section \ic{plane} will mean an element of $\Pl_0$ and the variables
$P$,$Q$,$R$ will range over elements of $\Pl_0$.

Note that when a triple is used to represent a point (or the difference between
two points, a \ic{vector}, so to speak) then the relations $\propapart, \propto,
\isosense$ are relevant to it, whereas if a tuple is used for components of a
plane (it may be thought of as a \ic{dual vector}) then the relations
$\propfromapart, \propfrom, \isosensefrom$ are relevant to it.

\subsubhead{The incidence relations}

\defn The \i{incidence} relations $\in_0$ and $\out_0$ between $\P_0$ and
$\L_0 \cup \Pl_0$ are defined by
$$\eqalign{
&a \in_0 (b,c) \iff a-b \propto c-b \cr
&a \in_0 P \ \iff\ a_1P_1+a_2P_2+a_3P_3 = P_4
}\qquad \eqalign{
&a \out_0\, (b,c) \iff a-b \propapart c-b \cr
&a \out_0 P \ \iff\ a_1P_1+a_2P_2+a_3P_3 \apart P_4
}$$
for any point $a$, line $(b,c)$ and plane $P$.

In this section I shall drop the \ic{$0$} subscript from \ic{$\in_0$} and
\ic{$\out_0$} for the sake of readability.

\theorem 0.57. $\in$ and $\out$ are a conjugate pair of relations.

\indentedlayout{

\proof

Note that $\in$ is the negation of $\out$, so we merely need verify that $\out$
respects apartness.

\medbreak

\under{$\forall a,b\ \forall l\ (a \out l \imp a \apart b \OR b \out l)$}

Consider any points $a,b$ and any line $l=(c,d)$ such that $a \out l$.

\ind Then $a-c \propapart d-c$,

\ind so by theorem~0.45(i) $a-b \propapart d-c \OR b-c \propapart d-c$,

\ind and so, applying theorem~0.43(ii) to the first disjunct,
$a-b \apart \0 \OR b-c \propapart d-c$,

\ind so $a \apart b \OR b \out l$.

This shows that $\forall a,b\ \forall l\ (a \out l \imp a \apart b \OR b \out
l)$.

\medbreak

\under{$\forall a,b\ \forall P\ (a \out P \imp a \apart b \OR b \out P)$}

Consider any points $a,b$ and any plane $P$ such that $a \out P$.

\ind Then $a_1P_1 + a_2P_2 + a_3P_3 \apart P_4$,

\ind so $a_1P_1 + a_2P_2 + a_3P_3 \apart b_1P_1 + b_2P_2 + b_3P_3 \OR
b_1P_1 + b_2P_2 + b_3P_3 \apart P_4$.

\ind Suppose $a_1P_1 + a_2P_2 + a_3P_3 \apart b_1P_1 + b_2P_2 + b_3P_3$.

\iind Then $a_1P_1 \apart b_1P_1 \OR a_2P_2 \apart b_2P_2 \OR a_3P_3 \apart
b_3P_3$,

\iind so $a_1 \apart b_1 \OR a_2 \apart b_2 \OR a_3 \apart b_3$,

\iind so $a \apart b$.

\ind This shows that $a_1P_1 + a_2P_2 + a_3P_3 \apart b_1P_1 + b_2P_2 + b_3P_3
\imp a \apart b$.

\ind Also, $b_1P_1 + b_2P_2 + b_3P_3 \apart P_4 \imp b \out P$.

\ind Thus $a \apart b \OR b \out P$.

This shows that $\forall a,b\ \forall P\ (a \out P \imp a \apart b \OR b \out
P)$.

\medbreak

\under{$\forall a\ \forall l,m\ (a \out m \imp a \out l \OR l \apart m)$}

Consider any point $a$ and any lines $l=(b,c)$ and $m=(d,e)$ such that $a \out
m$.

\ind Then $a-d \propapart e-d$,

\ind so by theorem~0.44(c$'$) $a-d \propapart c-b \OR c-b \propapart e-d$.

\ind Suppose $a-d \propapart c-b$.

\iind Then by theorem~0.45(i) $a-b \propapart c-b \OR b-d \propapart c-b$,

\iind so $a \out l \OR c-b \propapart d-b$,

\iind so $a \out l \OR l \apart m$.

\ind This shows that $a-d \propapart c-b \imp a \out l \OR l \apart m$.

\ind Also, $c-b \propapart e-d \imp l \apart m$.

\ind Thus $a \out l \OR l \apart m$.

This shows that $\forall a\ \forall l,m\ (a \out m \imp a \out l \OR l \apart
m)$.

\medbreak

\under{$\forall a\ \forall P,Q\ (a \out Q \imp a \out P \OR P \apart Q)$}

Consider any point $a$ and any planes $P,Q$ such that $a \out Q$.

\ind Then $\sum_j a_jQ_j \apart Q_4$.
(In this proof the indices $i,j$ range over $\{1,2,3\}$.)

\ind Since $P$ is a plane, choose $i$ such that $P_i \apart 0$.

\ind Hence $\sum_j a_jQ_j \apart \sum_j a_jP_jP_i\inv Q_i \OR
\sum_j a_jP_jP_i\inv Q_i \apart P_4P_i\inv Q_i \OR P_4P_i\inv Q_i \apart Q_4$,

\ind so $\exists j\ a_jQ_j \apart a_jP_jP_i\inv Q_i \OR \sum_j a_jP_j \apart
P_4 \OR P \propfromapart Q$,

\ind so $\exists j\ Q_j \apart P_jP_i\inv Q_i \OR a \out P \OR P \propfromapart
Q$,

\ind so $P \propfromapart Q \OR a \out P \OR P \propfromapart Q$ (as
quadruples),

\ind so $a \out P \OR P \apart Q$ (as planes).

This shows that $\forall a\ \forall P,Q\ (a \out Q \imp a \out P \OR P \apart
Q)$. \qed }

\theorem 0.58. $\forall a,b,c\ (\forall l\ a;b;c \out l \imp \apart\!(a,b,c))$

\indentedlayout {

\proof

Consider any points $a,b,c$ such that $\forall l\ a;b;c \out l$.

\ind Choose a point $d \equiv (a_1+1,a_2,a_3)$.

\ind Then $a \apart d$.

\ind Choose a line $l \equiv (a,d)$.

\ind Then by hypothesis $a;b;c \out l$,

\ind but in fact $a\in l$, so $b;c \out l$,

\ind so $b;c \apart a$.

\ind Suppose $c \apart a$.

\iind Choose a line $m \equiv (a,c)$.

\iind By hypothesis $a;b;c \out m$,

\iind but in fact $a,c \in m$, so $b \out m$,

\iind so $b \apart a$.

\ind This shows that $c \apart a \imp b \apart a$.

\ind Thus in both cases $b \apart a$.

\ind Similarly, permuting the variables, $c \apart b$ and $a \apart c$,

\ind so $\apart\!(a,b,c)$.

This shows that $\forall a,b,c\ (\forall l\ a;b;c \out l \imp \apart\!(a,b,c))$.
\qed }

\theorem 0.59. $\forall^\# P,Q\ \forall a\ ((P_1,P_2,P_3) \propfromapart
(Q_1,Q_2,Q_3) \OR a\out P;Q)$.

\indentedlayout{

\proof

Consider any separate planes $P,Q$ and any point $a$.

\ind Define triples $p \equiv (P_1,P_2,P_3)$ and $q \equiv (Q_1,Q_2,Q_3)$.

\ind Since $P \apart Q$, i.e., $P \propfromapart Q$, choose $i,j:\set{1,2,3,4}$
such that $P_i,Q_j \apart 0$ and $Q_i Q_j\inv P_j P_i\inv \apart 1$.

\ind Then $i \ne j$.

\ind It is immediate that $i,j:\set{1,2,3} \imp p \propfromapart q$.

\ind Suppose $i:\set{1,2,3}$ and $j=4$.

\iind Then $P_4 P_i\inv Q_i Q_4\inv \apart 1$, so $P_4 P_i\inv Q_i \apart Q_4$,

\iind so $P_4 P_i\inv Q_i \apart \sum_k a_k P_k P_i\inv Q_i \OR
\sum_k a_k P_k P_i\inv Q_i \apart \sum_k a_k Q_k \OR \sum_k a_k Q_k \apart Q_4$,
where $k$ ranges over $\set{1,2,3}$ in this proof,

\iind so $P_4 \apart \sum_k a_k P_k \OR \exists k\ a_k P_k P_i\inv Q_i \apart
a_k Q_k \OR a \out Q$,

\iind so $a \out P \OR \exists k\ P_k P_i\inv Q_i \apart Q_k \OR a \out Q$,

\iind so $p \propfromapart q \OR a \out P;Q$.

\ind This shows that $i:\set{1,2,3} \and j=4 \imp p \propfromapart q \OR a \out
P;Q$.

\ind Similarly $i=4 \and j:\set{1,2,3} \imp p \propfromapart q \OR a \out P;Q$.

\ind Thus in all three cases $p \propfromapart q \OR a \out P;Q$.

This shows that $\forall^\# P,Q\ \forall a\ ((P_1,P_2,P_3) \propfromapart
(Q_1,Q_2,Q_3) \OR a\out P;Q)$. \qed }

\defn For any separate points $a,b$ define a line $ab \equiv (a,b)$.

\theorem 0.60.

\item{(i)} $\forall^\# a,b\ a,b \in ab$

\item{(ii)} $\forall a,b,c\ (a \apart b \and c \out ab \iff c-a \propapart
b-a)$

\item{(iii)} $\forall l\ \forall a,b,c,d: l\ b-a \propto d-c$

\item{(iv)} $\forall^\# a,b\ \forall c\ (c \in ab \iff \exists t:\R\ c =
(1-t)a+tb)$

\item{(v)} $\forall a,b,c\ (c-a \propapart b-a \imp \exists P\ a,b,c \in
P)$

\item{(vi)} $\forall a,b,c\ \forall P\ (c-a \propapart b-a \and a,b,c \in
P \imp \forall d\ (d \out P \iff (d-a,c-a,b-a) \spans))$

\indentedlayout{

\proof

(i)

Consider any separate points $a,b$.

\ind Then $a-a = \0 \propto b-a$, so $a \in ab$,

\ind and $b-a \propto b-a$, so $b \in ab$.

This shows that $\forall^\# a,b\ a,b \in ab$.

\medbreak

(ii)

Consider any points $a,b,c$.

\ind Suppose $a \apart b$ and $c \out ab$.

\iind Then $(a,b)$ is a line and $c-a \propapart b-a$.

\ind This shows that $a \apart b \and c \out ab \imp c-a \propapart b-a$.

\ind Conversely suppose $c-a \propapart b-a$.

\iind Then $b-a \apart 0$, so $a \apart b$,

\iind so $(a,b)$ is a line and $c \out (a,b) = ab$.

\ind This shows that $c-a \propapart b-a \imp a \apart b \and c \out ab$.

This shows that $\forall a,b,c\ (a \apart b \and c \out ab \iff c-a \propapart
b-a)$.

\medbreak

(iii)

Consider any line $l \equiv (e,f)$ and any points $a,b,c,d \in l$.

\ind Then $a-e, b-e, c-e, d-e \propto f-e$ and $f-e \apart \0$,

\ind so $b-a \propto f-e \propto d-c$.

This shows that $\forall l\ \forall a,b,c,d\from l\ b-a \propto d-c$.

\medbreak

(iv)

Consider any separate points $a,b$ and any point $c$.

\ind Suppose $c \in ab$.

\iind Choose $j$ such that $a_j \apart b_j$.

\iind Now $c-a \propto b-a$, so $\forall i\ (c-a)_j (b-a)_j\inv (b-a)_i =
(c-a)_i$,

\iind so $t(b-a) = c-a$, where $t \equiv (c-a)_j (b-a)_j\inv$,

\iind so $c = (1-t)a + tb$.

\iind Thus $\exists t:\R\ c = (1-t)a+tb$.

\ind This shows that $c \in ab \imp \exists t:\R\ c = (1-t)a+tb$.

\ind Conversely suppose $\exists t:\R\ c = (1-t)a+tb$.

\iind Choose such a $t$.

\iind Then $c-a = t(b-a) \propto b-a$,

\iind so $c \in ab$.

\ind This shows that $\exists t:\R\ c = (1-t)a+tb \imp c \in ab$.

This shows that $\forall^\# a,b\ \forall c\ (c \in ab \iff \exists t:\R\ c =
(1-t)a+tb)$.

\medbreak

(v)

Consider any points $a,b,c$ such that $c-a \propapart b-a$.

\ind By theorem~0.53(i) choose a triple $z \apart \0$ such that $(c-a)\cdot
z, (b-a)\cdot z = 0$.

\ind Then $c \cdot z, b \cdot z = a \cdot z$.

\ind Choose a plane $P \equiv (z_1,z_2,z_3, a \cdot z)$.

\ind Then $a,b,c \in P$.

\ind Thus $\exists P\ a,b,c \in P$.

This shows that $\forall a,b,c\ (c-a \propapart b-a \imp \exists P\ a,b,c \in
P)$.

\medbreak

(vi)

Consider any points $a,b,c$ and any plane $P$ such that $c-a \propapart b-a$ and
$a,b,c \in P$.

\ind Define the triple $p \equiv (P_1,P_2,P_3) \apart \0$.

\ind Since $a,b,c \in P$ we have $(c-a)\cdot p = 0$ and $(b-a)\cdot p = 0$,

\ind so, for any point $d$,
$$\eqqalign\quad{
d \out P
&\iff d \cdot p \apart P_4 &\cr
&\iff (d-a) \cdot p \apart 0 &\text{since $a \in P$} \cr
&\iff (d-a,c-a,b-a) \spans &\text{by theorem~0.54(iv).} \cr
}$$

This shows that $\forall a,b,c\ \forall P\ (c-a \propapart b-a \and a,b,c \in P
\imp \forall d\ (d \out P \iff (d-a,c-a,b-a) \spans))$. \qed }

\medbreak\f
We thus construct $\IG(\Cal R)\equiv\igeom{_0}$, which will be shown in
theorem~1.22 to be an incidence geometry.

\defn In the case where $\orf{}$ is an ordered field, for any points
$a,b,c$ such that $b \times c + c \times a + a \times b \apart \0$ define a
plane $abc \equiv (p,P_4)$, where $p \equiv b \times c + c \times a + a \times
b$ and $P_4 \equiv a \cdot (b \times c)$.

\theorem 0.61. If $\orf{}$ is an ordered field then

\item{(i)} $\forall a,b,c\ (c-a \propapart b-a \iff b \times c + c
\times a + a \times b \apart \0)$

\item{(ii)} $\forall a,b,c\ (b \times c + c \times a + a \times b \apart \0
\imp a,b,c \in abc)$

\item{(iii)} $\forall a,b,c,d\ (b \times c + c \times a + a \times b \apart \0
\and d \out abc \iff d \cdot (b \times c + c \times a + a \times b) \apart a
\cdot (b \times c))$

\indentedlayout{

\proof

(i)

For any points $a,b,c$,
$$\eqqalign\quad{
c-a \propapart b-a
&\iff (c-a) \times (b-a) \apart \0 &\text{by theorem~0.55(ii)} \cr
&\iff c \times b - c \times a - a \times b + a \times a \apart \0
&\text{by theorem~0.55(i)} \cr
&\iff b \times c + c \times a + a \times b \apart \0. &\cr
}$$

\medbreak

(ii)

Consider any points $a,b,c$ such that $b \times c + c \times a + a \times b
\apart \0$.

\ind Consider the plane $abc \equiv (p,P_4)$, where $p \equiv b \times c + c
\times a + a \times b$ and $P_4 \equiv a \cdot (b \times c)$.

\ind Then by theorem~0.55(vi,v) $a\cdot p = a\cdot (b \times c) = P_4$
and $b\cdot p = b\cdot (c \times a) = P_4$ and $c\cdot p = c\cdot (a \times b) =
P_4$,

\ind so $a,b,c \in abc$.

This shows that $\forall a,b,c\ (b \times c + c \times a + a \times b \apart \0
\imp a,b,c \in abc)$.

\medbreak

(iii)

Consider any points $a,b,c,d$.

\ind Suppose $b \times c + c \times a + a \times b \apart \0$ and $d \out abc$.

\iind Consider the plane $abc \equiv (p,P_4)$, where $p \equiv b \times c + c
\times a + a \times b$ and $P_4 \equiv a \cdot (b \times c)$.

\iind Since $d \out abc$, we have $d\cdot p \apart P_4$.

\ind This shows that $(b-a)\times(c-a) \apart \0 \and d \out abc \imp
d \cdot (b \times c + c \times a + a \times b) \apart a \cdot (b \times c)$.

\ind Conversely, suppose $d \cdot (b \times c + c \times a + a \times b) \apart
a \cdot (b \times c)$.

\iind Then $(d-a) \cdot (b \times c + c \times a + a \times b) \apart 0$,

\iind so by theorem~0.48(v) $b \times c + c \times a + a \times b \apart
\0$,

\iind so there is a plane $abc$, and $d \out abc$.

\ind This shows that $d \cdot (b \times c + c \times a + a \times b) \apart
a \cdot (b \times c) \imp b \times c + c \times a + a \times b \apart \0 \and d
\out abc$.

This shows that $\forall a,b,c,d\ (b \times c + c \times a + a \times b \apart
\0 \and d \out abc \iff d \cdot (b \times c + c \times a + a \times b) \apart a
\cdot (b \times c))$. \qed }

\subsubhead{The betweenness relation}

\defn The ternary \i{betweenness} $\B_0$ relation on $\P_0$ is defined by
$$ \forall a,b,c\ (\B_0(a,b,c) \iff a-b \isosense b-c). $$

\theorem 0.62.

\item{(i)} $\forall a,b,c\ (\B_0(a,b,c) \iff a \apart c \and \exists t:\R\
(0 < t < 1 \and b = (1-t)a + tc))$

\item{(ii)} $\forall a,c\ \forall p\ \forall x:\R\ (a \cdot p < x < c \cdot
p \imp \exists b\ (\B_0(a,b,c) \and b \cdot p = x))$

\item{(iii)} $\forall a,b,c\ (\B_0(a,b,c) \imp \forall p\ (a \cdot p < b
\cdot p \iff b \cdot p < c \cdot p))$

\item{(iv)} $\forall a,b,c\ (\B_0(a,b,c) \imp \forall p\ \forall x:\R\ (x <
a \cdot p,\, c \cdot p \imp x < b \cdot p))$

\item{(v)} $\forall a,b,c\ (\B_0(a,b,c) \imp \forall p\ \forall x:\R\ (x >
a \cdot p,\, c \cdot p \imp x > b \cdot p))$

\medskip\f
where $a,b,c$ range over points and $p$ ranges over triples (not interpreted as
points).

\indentedlayout{

\proof

(i)

Consider any points $a,b,c$.

\ind Suppose $\B_0(a,b,c)$.

\iind Thus $a-b \isosense b-c$,

\iind so $a-b \apart \0$.

\iind Choose $s>0$ such that $s(a-b) = b-c$.

\iind Then by theorem~0.42(iii) $a-c = (s+1)(a-b) \apart \0$, i.e., $a \apart
c$.

\iind Define $t \equiv (s+1)\inv$.

\iind Then $0 < t < 1$,

\iind and $(s+1)b = sa+c$, so $b = (1-t)a + tc$.

\iind Thus $\exists t:\R\ (0 < t < 1 \and b = (1-t)a + tc)$.

\ind This shows that $\B_0(a,b,c) \imp a \apart c \and \exists t:\R\ (0 < t <
1 \and b = (1-t)a + tc)$.

\ind Conversely suppose $a \apart c$ and $\exists t:\R\ (0 < t < 1 \and b =
(1-t)a + tc)$.

\iind Choose such a $t$.

\iind By theorem~0.42(iii) $a-b = t(a-c) \apart \0$.

\iind Also $t(b-c) = (1-t)(a-b)$, so $b-c = (t\inv-1)(a-b)$, where $t\inv-1 >
0$.

\iind Thus $a-b \isosense b-c$,

\iind so $\B_0(a,b,c)$.

\ind This shows that $a \apart c \and \exists t:\R\ (0 < t < 1 \and b = (1-t)a +
tc) \imp \B_0(a,b,c)$.

This shows that $\forall a,b,c\ (\B_0(a,b,c) \iff a \apart c \and \exists t:\R\
(0 < t < 1 \and b = (1-t)a + tc))$.

\medbreak

(ii)

Consider any points $a,c$, any triple $p$, and any $x:\R$, such that $a \cdot p
< x < c \cdot p$.

\ind Then $(a-c) \cdot p < 0$, so by theorem~0.48(v) $a \apart c$.

\ind Choose the point $b \equiv (c \cdot p - x)(c\cdot p - a\cdot p)\inv a +
(x-a \cdot p)(c \cdot p - a\cdot p)\inv c$.

\ind Note that $1 = (c \cdot p - x)(c\cdot p - a\cdot p)\inv +
(x-a \cdot p)(c \cdot p - a\cdot p)\inv$,

\ind and $0 < c \cdot p - x,\ x-a \cdot p,\ c \cdot p - a\cdot p$,

\ind so $0 < (c \cdot p - x)(c\cdot p - a\cdot p)\inv,\
(x-a \cdot p)(c \cdot p - a\cdot p)\inv$,

\ind so by part~(i) $\B_0(a,b,c)$,

\ind and by theorem~0.23(xxxiii)
$$ b \cdot p - x = (c \cdot p - x)(c\cdot p - a\cdot p)\inv (a\cdot p - x)
+ (x-a \cdot p)(c \cdot p - a\cdot p)\inv (c\cdot p - x) = 0. $$

\ind Thus $\exists b\ (\B_0(a,b,c) \and b \cdot p = x)$.

This shows that $\forall a,c\ \forall p\ \forall x:\R\ (a \cdot p < x < c \cdot
p \imp \exists b\ (\B_0(a,b,c) \and b \cdot p = x))$.

\medbreak

(iii)

Consider any points $a,b,c$ such that $\B_0(a,b,c)$, and any triple $p$.

\ind By part~(i) choose $t:\R$ such that $0 < t < 1$ and $b = ta+(1-t)c$.

\ind Then $t(a-b) = (t-1)(c-b)$,

\ind so $a \cdot p < b \cdot p \iff (a-b) \cdot p < 0 \iff t(a-b) \cdot p
< 0 \iff (t-1)(c-b) \cdot p < 0 \iff (c-b) \cdot p > 0 \iff b \cdot p < c \cdot
p$.

This shows that $\forall a,b,c\ (\B_0(a,b,c) \imp \forall p\ (a \cdot p < b
\cdot p \iff b \cdot p < c \cdot p))$.

\medbreak

(iv)

Consider any points $a,b,c$ such that $\B_0(a,b,c)$, and any triple $p$ and
$x:\R$ such that $x < a \cdot p,\, c \cdot p$.

\ind By part~(i) choose $t:\R$ such that $0 < t < 1$ and $b = ta+(1-t)c$.

\ind Then $x = tx + (1-t)x < ta \cdot p + (1-t)c \cdot p = b \cdot p$.

This shows that $\forall a,b,c\ (\B_0(a,b,c) \imp \forall p\ \forall x:\R\ (x <
a \cdot p,\, c \cdot p \imp x < b \cdot p))$.

\medbreak

(v) is similar to (iv). \qed }

\medbreak\f
We thus construct $\IOG(\Cal R)\equiv\iogeom{_0}$, which will be shown in
theorem~2.117 to be an incidence-order geometry.

\theorem 0.63. If $\orf{}$ is an ordered field then

\item{(i)} $\forall a,b,c\ (\B_0(a,b,c) \imp ((a-b)\cdot(b-c))^2 =
\norm{a-b}^2\norm{b-c}^2)$,

\item{(ii)} if $\orf{}$ is Pythagorean then \newline
$\forall a,b,c\ (\B_0(a,b,c) \imp (a-b)\cdot(b-c) = \norm{a-b}\norm{b-c})$.

\indentedlayout{

\proof

(i)

Consider any points $a,b,c$ such that $\B_0(a,b,c)$.

\ind Thus $a-b \isosense b-c$,

\ind so choose $t>0$ such that $t(b-c) = a-b$.

\ind Then $(a-b)\cdot(b-c) = t\norm{b-c}^2$ and $\norm{a-b}^2 =
t^2\norm{b-c}^2$,

\ind so $((a-b)\cdot(b-c))^2 = t^2\norm{b-c}^4 = \norm{a-b}^2 \norm{b-c}^2$.

This shows that $\forall a,b,c\ (\B_0(a,b,c) \imp ((a-b)\cdot(b-c))^2 =
\norm{a-b}^2\norm{b-c}^2)$.

\medbreak

(ii) Now assume $\orf{}$ is Pythagorean.

Consider any points $a,b,c$ such that $\B_0(a,b,c)$.

\ind Thus $a-b \isosense b-c$,

\ind so $a-b,\, b-c \apart \0$, so $\norm{a-b}$ and $\norm{b-c}$ exist.

\ind Choose $t>0$ such that $t(b-c) = a-b$.

\ind Then $(a-b)\cdot(b-c) = t\norm{b-c}^2 > 0$,

\ind and by part~(i) $((a-b)\cdot(b-c))^2 = \norm{a-b}^2\norm{b-c}^2$,

\ind so by theorem~0.23(xxix) $(a-b)\cdot(b-c) = \norm{a-b}\norm{b-c} \OR
(a-b)\cdot(b-c) = -\norm{a-b}\norm{b-c}$.

\ind We may rule out the second disjunct because $\norm{a-b}\norm{b-c} \ge 0$.

\ind So $(a-b)\cdot(b-c) = \norm{a-b}\norm{b-c}$.

This shows that $\forall a,b,c\ (\B_0(a,b,c) \imp (a-b)\cdot(b-c) =
\norm{a-b}\norm{b-c})$. \qed }

\subsubhead{The length order and congruence relations}
Now assume $\Cal R$ is a substantial Pythagorean ordered field.

\defn The binary \i{length order} relation $\shorter_0$ on line segments is
defined by
$$ \seg ab \shorter_0 \seg cd \iff \norm{b-a}^2 < \norm{d-c}^2 $$
for any points $a,b,c,d$.

This order generates a distinction relation $\incong_0$ (\i{difference of
length}) and an equivalence relation $\cong_0$ (\i{congruence}), on line
segments, defined by
$$\eqalign{
\seg ab \cong_0 \seg cd &\iff \norm{b-a}^2 = \norm{d-c}^2 \cr
\seg ab \incong_0\; \seg cd &\iff \norm{b-a}^2 \apart \norm{d-c}^2
}$$
for any points $a,b,c,d$.

\medbreak\f
We thus construct $\IOCG(\Cal R)\equiv\iocgeom{_0}$, which will be shown in
theorem~4.140 to be an incidence-order-congruence geometry.

\subhead{0.23. Weak counterexamples}
Weak counterexamples are a technique for identifying propositions that are not
valid constructively.

\defn A \i{weak counterexample} to a general proposition $\forall x\ B(x)$ is a
theorem of the form

$\forall P\ \exists x\ (B(x) \imp I(P))$,

\smallskip\f
which implies

$\forall x\ B(x) \imp \forall P\ I(P)$,

\smallskip\f
where $P$ ranges over all decidable properties of natural numbers, and $I(P)$ is
a formula that is logically valid classically but not constructively, such as

\item{(i)} $\exists n\ P(n) \OR \NOT\exists n\ P(n)$

\item{(ii)} $\NOT\exists n\ P(n) \OR \NOT\NOT\exists n\ P(n)$

\item{(iii)} $\NOT\NOT\exists n\ P(n) \imp \exists n\ P(n)$.

\medskip\f
See reference [8] in the reference list above for a full exposition of this
concept.

More specifically, in the case of geometric propositions, a \i{weak
counterexample} to a proposition $A$ is a proof of $A \imp B$, where $B$ is an
analytic proposition such as $\forall t:\R\ (t \apart 0 \OR t = 0)$ or $\forall
t:\R\ (t \le 0 \OR t \ge 0)$ that already has a weak counterexample.

Here is an example that will be used later.

\theorem 0.64. For the ordered field of real numbers $\orf{}$,

\item{(i)} $\forall u:\R^2\ \exists v:\R^2\ (\norm v^2 = 1 \and u \propto v)
\imp \forall t:\R\ (t \le 0 \OR t \ge 0)$

\item{(ii)} $\forall u:\R^3\ \exists v:\R^3\ (\norm v^2 = 1 \and u \propto v)
\imp \forall t:\R\ (t \le 0 \OR t \ge 0)$

\indentedlayout{

\proof

I shall only prove part~(ii); part~(i) is the same, with the third dimension removed.

Suppose $\forall u:\R^3\ \exists v:\R^3\ (\norm v^2 = 1 \and u \propto v)$.

\ind Define a function $f:\R\to\R^3$ by $\forall t:\R\ f(t) \equiv
(\max(t,0),\min(t,0),0)$. (Recall the $\max$ and $\min$ functions for reals,
defined in \S0.19.)

\ind Consider any $t:\R$.

\iind By hypothesis, choose $v:\R^3$ such that $\norm v^2 = 1$ and $f(t) \propto
v$.

\iind Then $v_1^2+v_2^2+v_3^2=1$,

\iind so $v_1^2 \apart 0 \OR v_2^2 \apart 0 \OR v_2^3 \apart 0$,

\iind so $v_1 \apart 0 \OR v_2 \apart 0 \OR v_3 \apart 0$.

\iind Suppose $t < 0$.

\iiind Then $f(t) = (0,t,0)$.

\iiind Since $f(t) \propto v$, we have $0 = 0v_2 = tv_1$ and $0 = 0v_2 = tv_3$,

\iiind so $v_1,v_3 = 0$.

\iind This shows that $t < 0 \imp v_1,v_3 = 0$.

\iind Hence $v_1;v_3 \apart 0 \imp t \ge 0$.

\iind Suppose $t > 0$.

\iiind Then $f(t) = (t,0,0)$.

\iiind Since $f(t) \propto v$, we have $0 = 0v_1 = tv_2$ and $0 = 0v_1 = tv_3$,

\iiind so $v_2,v_3 = 0$.

\iind This shows that $t > 0 \imp v_2,v_3 = 0$.

\iind Hence $v_2;v_3 \apart 0 \imp t \le 0$.

\iind Consequently $t \le 0 \OR t \ge 0$.

\ind This shows that $\forall t:\R\ (t \le 0 \OR t \ge 0)$.

This shows that $\forall u:\R^3\ \exists v:\R^3\ (\norm v^2 = 1 \and u \propto
v) \imp \forall t:\R\ (t \le 0 \OR t \ge 0)$. \qed }

\newpage

\ifx\globalsisloaded\relax\else
\let\globalsisloaded=\relax\fi

\def\runninghead{\S1: Incidence geometries}

\head{Chapter 1: Incidence Geometries}

\bigbreak\f
\S1.1. Incidence geometries

\f
\S1.2. Basic incidence theorems

\f
\S1.3. Collinearity and contralinearity

\f
\S1.4. A line lying in or out of a plane

\f
\S1.5. Coplanarity and contraplanarity

\f
\S1.6. Meeting lines and planes, and skew lines

\f
\S1.7. The closest-point hypotheses

\f
\S1.8. Triple models

\f
\S1.9. The independence of the incidence axioms

\subhead{1.1. Incidence geometries}
Incidence geometry is solely concerned with the concept of a point's lying in or
out of a line or a plane. It has no concept of the order of points on a line, or
distance.

\defn An \i{incidence geometry} is a quadruple $\igeom{}$, where $\P,\L,\Pl$
are disjoint sharp sets and $\out$ is a binary relation between $\P$ and
$\L\cup\Pl$, satisfying the following axioms (where the variables
$a$,$b$,$c$,$d$ range over $\P$, $l$,$m$,$n$ range over $\L$, and $P$,$Q$,$R$
range over $\Pl$).

\medskip

1.1 $\out$ respects apartness

1.2 $\forall^\# a,b\ \exists l\ a,b\in l$

1.3 $\forall^\# a,b\ \forall^\# l,m\ (a,b \in l \imp a;b \out m)$

1.4 $\forall l\ \exists^\# a,b\ a,b \in l$

1.5 $\forall a,b,c\ (\forall l\ a;b;c \out l \imp \exists P\ a,b,c \in P)$

1.6 $\forall a,b,c\ (\forall l\ a;b;c \out l \imp \forall^\# P,Q\ (a,b,c \in P
\imp a;b;c \out Q))$

1.7 $\forall P\ \exists a,b,c\from P\ \forall l\ a;b;c \out l$

1.8 $\forall^\# P,Q\ \forall a\from P,Q\ \exists b\!\apart\!a\ b \in P,Q$

1.9 $\forall P\ \forall l\ \forall^\# a,b\from P,l\ \forall c\out P\ c \out l$

1.10 $\exists a,b,c\ \forall l\ a;b;c \out l$

1.11 $\exists a,b,c,d\ \forall P\ a;b;c;d \out P$

\medskip\f
where $\in$ is the negation of $\out$; thus $\in,\out$ is a conjugate pair of
binary relations between $\P$ and $\L \cup \Pl$.

\terminology Elements of $\P$ are called \i{points}; elements of $\L$ are called
\i{lines}; elements of $\Pl$ are called \i{planes}.

We say that a point $a$ \i{lies on} a line $l$, or $a$ \i{is a point of} $l$, or
$a$ \i{is incident to} $l$, or $l$ \i{contains} $a$, iff $a \in l$. We say $a$
\i{lies off}, or \i{out of}, $l$ iff $a \out l$.

We say that a point $a$ \i{lies on} a plane $P$, or $a$ \i{is a point of} $P$,
or $a$ \i{is incident to} $P$, or $P$ \i{contains} $a$, iff $a \in P$. We say
$a$ \i{lies off}, or \i{out of}, $P$ iff $a \out P$.

The set of points $a$ such that $a \in l$ is called $points(l)$. The set of
points $a$ such that $a \in P$ is called $points(P)$. A line or plane is \i{not}
to be identified with the set of its incident points.

\medbreak
These axioms arise naturally from constructivising Hilbert's axioms of
incidence, expressing them in positive form (i.e., in terms of $\out$ rather
than $\in$ where possible). Axiom~1.1 would not be necessary in classical logic
(we would only have $\in$, not $\out$, and it would be taken for granted that it
respects equality). Axioms~1.2 and 1.3 say that every two separate points lie on
a unique line (the contrapositive of 1.3 is $\forall^\# a,b\ \forall l,m\ (a,b
\in l,m \imp l = m)$), and so correspond to Hilbert's axioms~I,1 and I,2.
(Note that axiom~1.2 is nearly redundant: see \S1.9.)
Axioms~1.5 and 1.6 say that every three points lying away from any one line (I
shall call these \i{contralinear} points) lie on a unique plane; this
corresponds to Hilbert's axioms~I,3 and I,4. Axiom~1.8 is Hilbert's axiom~I,6;
axiom~1.9 is Hilbert's axiom~I,5. Axioms~1.4, 1.7 and 1.11 are Hilbert's
axiom~I,7. Axiom~1.10 is not on Hilbert's list, but it is certainly highly
desirable, in order to rule out one-dimensional geometries, and it does not 
follow from the other axioms (see \S1.9).

\medbreak\f
In this chapter (until we consider triple models in \S1.8), consider an
arbitrary incidence geometry $\igeom{}$.

\subhead{1.2. Basic incidence theorems}

\theorem 1.1.

\item{(i)} $\forall l,m\ (l \apart m \iff \exists a\from l\ a \out m)$

\item{(ii)} $\forall l,m\ (l = m \iff \forall a\from l\ a \in m \iff \forall
a\from m\ a \in l \iff \forall a\ (a \in l \iff a \in m) \iff {\forall a \out l\
a \out m} \iff {\forall a\out m\ a\out l} \iff \forall a\ (a \out l \iff a \out
m))$

\item{(iii)} $\forall P,Q\ (P \apart Q \iff \exists a\from P\ a \out Q)$

\item{(iv)} $\forall P,Q\ (P = Q \iff \forall a\from P\ a \in Q \iff \forall
a\from Q\ a \in P \iff \forall a\ (a \in P \iff a \in Q) \iff \newline \forall
a\out P\ a \out Q \iff \forall a\out Q\ a \out P \iff \forall a\ (a \out P \iff
a \out Q))$

\indentedlayout{

\proof

(i)

Consider any lines $l,m$.

\ind Suppose $l \apart m$.

\iind By axiom~1.4 choose points $b,c\from l$ such that $b \apart c$.

\iind By axiom~1.3 $b;c \out m$,

\iind so $\exists a\from l\ a \out m$.

\ind This shows that $l \apart m \imp \exists a\from l\ a \out m$.

\ind Conversely, if $\exists a\from l\ a \out m$ then $l \apart m$, since $\out$
respects apartness.

This shows that $\forall l,m\ (l \apart m \iff \exists a\from l\ a \out m)$.

\medbreak

(ii)

Consider any lines $l,m$.

\ind Suppose $l=m$.

\iind Since $\out$ respects apartness it respects equality,

\iind so $\forall a\ (a \out l \iff a \out m)$.

\ind This shows that $l=m$ implies $\forall a\ (a \out l \iff a \out m)$. (1)

\ind $\forall a\ (a \out l \iff a \out m)$ means $\forall a \out
l\ a \out m \and \forall a\out m\ a\out l$. (2)

\ind By contraposition, $\forall a\ (a \out l \iff a \out m)$ implies
$\forall a\ (a \in l \iff a \in m)$. (3)

\ind $\forall a\ (a \in l \iff a \in m)$ means $\forall a\from l\
a \in m \and \forall a\from m\ a \in l$. (4)

\ind By part~(i) $l \apart m$ implies $\exists a\from l\ a \out m$,

\ind so by contraposition $\forall a\from l\ a \in m$ implies $l=m$, (5)

\ind and similarly $\forall a\from m\ a \in l$ implies $l=m$. (6)

\ind (1)--(6) show that $l = m$ iff $\forall a\from l\ a \in m$ iff $\forall
a\from m\ a \in l$ iff $\forall a\ (a \in l \iff a \in m)$ iff $\forall a \out
l\ a \out m$ iff $\forall a\out m\ a\out l$ iff $\forall a\ (a \out l \iff a
\out m)$.

This proves part~(ii).

\medbreak

(iii)

Consider any planes $P,Q$.

\ind Suppose $P \apart Q$.

\iind By axiom~1.7 choose points $b,c,d\from P$ such that $\forall l\ b;c;d
\out l$.

\iind By axiom~1.6 $b;c;d \out Q$,

\iind so $\exists a\from P\ a \out Q$.

\ind This shows that $P \apart Q \imp \exists a\from P\ a \out Q$.

\ind Conversely, if $\exists a\from P\ a \out Q$ then $P \apart Q$ since
$\apart$ respects apartness.

This shows that $\forall P,Q\ (P \apart Q \iff \exists a\from P\ a \out Q)$.

\medbreak

(iv) is proved just like (ii). \qed }

\theorem 1.2.

\item{(i)} $\forall^\# a,b\ \exists!l\ a,b \in l$

\item{(ii)} $\forall^\# a,b\ \forall^\# l,m\ a;b \out l;m$

\indentedlayout{

\proof

(i)

Consider any separate points $a,b$.

\ind By axiom~1.2, choose a line $l$ such that $a,b \in l$.

\ind Consider any line $m$.

\iind If $l=m$ then $a,b\in m$.

\iind Conversely, axiom~1.3 gives $l \apart m \imp a;b \out m$,

\iind so by contraposition $a,b \in m \imp l=m$.

\ind This shows that $\forall m\ (l=m \iff a,b \in m)$.

\ind Thus $\exists l\, \forall m\ (l=m \iff a,b \in m)$, i.e. $\exists!l\ a,b
\in l$.

This shows that $\forall^\# a,b\ \exists!l\ a,b \in l$.

\medbreak

(ii)

Consider any separate points $a,b$ and any separate lines $l,m$.

\ind By axiom 1.2, choose a line $n$ such that $a,b \in n$.

\ind Since $l \apart m$, we have $l \apart n \OR n \apart m$. (1)

\ind Suppose $l \apart n$.

\iind Then by axiom~1.3 (applied to $n$ and $l$) $a;b \out l$.

\ind This shows that $l \apart n \imp a;b \out l$. (2)

\ind Suppose $n \apart m$.

\iind Then by axiom~1.3 (applied to $n$ and $m$) $a;b \out m$.

\ind This shows that $n \apart m \imp a;b \out m$. (3)

\ind From (1), (2) and (3), $a;b \out l;m$.

This shows that $\forall^\# a,b\ \forall^\# l,m\ a;b \out l;m$. \qed }

\defn For any points $a,b$ such that $a \apart b$, the unique line $l$ such
that $a,b \in l$ (given by theorem~1.2(i)) is known as $ab$.

\theorem 1.3.

\item{(i)} $\forall^\# a,b\ \forall l\ (ab \apart l \iff a;b \out l)$

\item{(ii)} $\forall^\# a,b\ \forall^\# c,d\ (ab \apart cd \imp a \apart c
\OR b \apart d)$

\indentedlayout{

\proof

(i)

Consider any separate points $a,b$ and any line $l$.

\ind If $ab \apart l$ then by axiom~1.3 $a;b \out l$.

\ind If $a;b \out l$ then by theorem~1.1(i) $ab \apart l$.

This shows that $\forall^\# a,b\ \forall l\ (ab \apart l \iff a;b \out l)$.

\medbreak

(ii)

Consider any separate points $a,b$ and any separate points $c,d$ such that $ab
\apart cd$.

\ind By axiom~1.3 $a;b \out cd$.

\ind If $a \out cd$ then $a \apart c \OR c \out cd$, i.e., $a \apart c$.

\ind If $b \out cd$ then $b \apart d \OR d \out cd$, i.e., $b \apart d$.

\ind Thus $a \apart c \OR b \apart d$.

This shows that $\forall^\# a,b\ \forall^\# c,d\ (ab \apart cd \imp a \apart c
\OR b \apart d)$. \qed }

\theorem 1.4.

\item{(i)} $\forall l\ \forall a\ \exists b\from l\ a \apart b$

\item{(ii)} $\forall P\ \forall l\ \exists a\from P\ a \out l$

\item{(iii)} $\forall l\ \exists a\ a \out l$

\item{(iv)} $\forall P\ \exists a\ a \out P$

\indentedlayout{

\proof

(i)

Consider any line $l$ and point $a$.

\ind By axiom~1.4, choose points $c,d\from l$ such that $c \apart d$.

\ind Then $c \apart a \OR a \apart d$,

\ind so choose $b$ as $c$ or $d$, such that $a \apart b$.

\ind Thus $\exists b\from l\ a \apart b$.

This shows that $\forall l\ \forall a\ \exists b\from l\ a \apart b$.

\medbreak

(ii)

Consider any plane $P$ and line $l$.

\ind By axiom~1.7, choose points $b,c,d\from P$ such that $\forall l\ b;c;d
\out l$.

\ind Then $b;c;d \out l$.

\ind Choose $a$ as $b$, $c$ or $d$, such that $a \out l$.

\ind Thus $\exists a\from P\ a \out l$.

This shows that $\forall P\ \forall l\ \exists a\from P\ a \out l$.

\medbreak

(iii)

Consider any line $l$.

\ind By axiom 1.10, choose points $b,c,d$ such that $\forall l\ b;c;d \out l$.

\ind Then $b;c;d \out l$.

\ind Choose a point $a$ as $b$, $c$ or $d$, such that $a \out l$.

\ind Thus $\exists a\ a \out l$.

This shows that $\forall l\ \exists a\ a \out l$.

\medbreak

(iv)

Consider any plane $P$.

\ind By axiom~1.11, choose points $b,c,d,e$ such that
$\forall P\ b;c;d;e \out P$.

\ind Then $b;c;d;e \out P$.

\ind Choose $a$ as $b$, $c$, $d$ or $e$, such that $a \out P$.

\ind Thus $\exists a\ a \out P$.

This shows that $\forall P\ \exists a\ a \out P$. \qed }

\subhead{1.3. Collinearity and contralinearity}

\defn Points $a,b,c$ are \i{collinear} iff $\exists l\ a,b,c \in l$.

\defn Points $a,b,c$ are \i{contralinear} iff any of the following equivalent
conditions holds.

\item{(a)} $\forall l\ a;b;c \out l$

\item{(b)} $a \apart b \and c \out ab$

\item{(c)} $b \apart c \and a \out bc$

\item{(d)} $c \apart a \and b \out ca$

\medskip\f
The quantifiers \ic{$\forall^\text{cl}a,b,c$} and \ic{$\exists^\text{cl}a,b,c$}
mean \ic{for any contralinear points $a,b,c$} and \ic{there exist contralinear
points $a,b,c$}.

\theorem 1.5. For any points $a,b,c$,

\item{(i)} the four conditions for $a,b,c$ to be contralinear are equivalent

\item{(ii)} $(a,b,c \cl) \imp \apart\!(a,b,c)$

\item{(iii)} $(a,b,c \text{ collinear}) \imp \NOT(a,b,c \cl)$

\item{(iv)} $(a \apart b \OR b \apart c \OR c \apart a) \and
\NOT(a,b,c \cl) \imp (a,b,c \text{ collinear})$

\item{(v)} $a,b,c \cl \imp \forall d\ (a,b,d \cl \OR a,c,d \cl \OR \newline
{b,c,d \cl})$

\indentedlayout{

\proof

(i)

\under{(a)$\imp$(b)}

Assume (a).

\ind By axiom~1.5, choose a plane $P$ such that $a,b,c \in P$.

\ind By theorem~1.4(iv), choose a point $d \out P$.

\ind Then $d \apart a$.

\ind Applying (a) to the line $da$ gives $a;b;c \out da$,

\ind so $b \out da \OR c \out da$,

\ind so $b \apart a \OR c \apart a$. (1)

\ind Suppose $c \apart a$.

\iind Then, applying (a) to the line $ca$ gives $a;b;c \out ca$,

\iind so $b \out ca$,

\iind so $b \apart a$.

\ind This shows that $c \apart a \imp b \apart a$.

\ind From this and (1), $b \apart a$,

\ind so $a \apart b$.

\ind Applying (a) to the line $ab$ gives $a;b;c \out ab$,

\ind so $c \out ab$.

\ind We have shown that $a \apart b \and c \out ab$, i.e., (b).

This shows (a)$\imp$(b).

\medbreak
\under{(b)$\imp$(a)}

Assume (b): $a \apart b \and c \out ab$.

\ind Now $b \in ab$ but $c \out ab$, so $b \apart c$;

\ind and $c \in bc$ but $c \out ab$, so $ab \apart bc$.

\ind Consider any line $l$.

\iind Then $ab \apart l \OR l \apart bc$.

\iind Theorem~1.3(i) gives $ab \apart l \imp a;b \out l$
and $l \apart bc \imp b;c \out l$.

\iind Thus in either case we have $a;b;c \out l$.

\ind This shows that $\forall l\ a;b;c \out l$, i.e., (a).

This shows that (b)$\imp$(a).

\under{(a)$\iff$(c) and (a)$\iff$(d)} are obtained from (a)$\iff$(b)
by permuting the variables.

This completes the proof of the equivalence of (a),(b),(c),(d).

\medbreak

(ii) follows immediately from the conditions (b)--(d)

\medbreak

(iii)

Suppose $a,b,c$ are collinear.

\ind Choose $l$ such that $a,b,c\in l$.

\ind Suppose $a,b,c$ are contralinear.

\iind Then $a;b;c \out l$,

\iind contradicting $a,b,c \in l$.

\ind This shows that $a,b,c$ are not contralinear.

This shows that $(a,b,c \text{ collinear}) \imp \NOT(a,b,c \cl)$.

\medbreak

(iv)

Suppose $a \apart b$ and $a,b,c$ are not contralinear.

\ind By condition~(b) for contralinearity, $\NOT\, c \out ab$,

\ind so $c \in ab$,

\ind so $a,b,c \in ab$,

\ind so $a,b,c$ are collinear.

This shows that $a \apart b \imp \NOT(a,b,c \cl) \imp (a,b,c \text{
collinear})$.

Similarly, by permuting the variables, $b \apart c \and \NOT(a,b,c \cl) \imp
(a,b,c \text{ collinear})$ and $c \apart a\and\NOT(a,b,c \cl) \imp (a,b,c \text{
collinear})$.

Hence $(a \apart b \OR b \apart c \OR c \apart a) \and \NOT(a,b,c \cl) \imp
(a,b,c \text{ collinear})$.

\medbreak

(v)

Suppose $a,b,c$ are contralinear.

\ind Then $\apart\!(a,b,c)$.

\ind Consider any point $d$.

\iind Since $a \apart b$, we have $a \apart d \OR d \apart b$. (1)

\iind Suppose $a \apart d$.

\iiind Now, $c \out ab$, so $ab \apart ac$,

\iiind so by theorem~1.2(ii) $a;d \out ab;ac$,

\iiind i.e., $d \out ab;ac$.

\iind This shows that $a \apart d \imp d \out ab;ac$. (2)

\iind Similarly, $d \apart b \imp d \out bc;ab$. (3)

\iind By (1), (2) and (3), $d \out ab;ac;bc$,

\iind so $a,b,d \cl \OR a,c,d \cl \OR b,c,d \cl$.

\ind This shows that $\forall d\ (a,b,d \cl \OR a,c,d \cl \OR b,c,d \cl)$.

This shows that $a,b,c \cl \imp \forall d\ (a,b,d \cl \OR a,c,d \cl \OR b,c,d
\cl)$. \qed }

\theorem 1.6. $\forall a,b,c,d\ (a,d \apart b,c \and ab \apart cd \imp ac
\apart bd)$

\indentedlayout{

\proof

Consider any points $a,b,c,d$ such that $a,d \apart b,c$ and $ab \apart cd$.

\ind Then by theorem~1.3(i) $a \out cd \OR b \out cd$,

\ind so $d \out ac \OR c \out bd$, respectively,

\ind so in either case by theorem~1.1(i) $ac \apart bd$.

This shows that $\forall a,b,c,d\ (a,d \apart b,c \and ab \apart cd \imp ac
\apart bd)$. \qed }

\theorem 1.7.

\item{(i)} $\forall^{\text{cl}}a,b,c\ \exists!P\ a,b,c \from P$

\item{(ii)} $\forall^{\text{cl}}a,b,c\ \forall^\# P,Q\ a;b;c \out P;Q$

\indentedlayout{

\proof

(i)

Consider any contralinear points $a,b,c$.

\ind By axiom~1.5, choose a plane $P$ such that $a,b,c \in P$.

\ind Consider any plane $Q$.

\iind If $P=Q$ then $a,b,c \in Q$.

\iind Conversely, axiom~1.6 gives $P \apart Q \imp a;b;c \out Q$,

\iind so by contraposition $a,b,c \in Q \imp P = Q$.

\ind This shows that $\forall Q\ (P = Q \iff a,b,c \in Q)$.

\ind Thus $\exists P \, \forall Q\ (P = Q \iff a,b,c \in Q)$, i.e.,
$\exists!P\ a,b,c \in P$.

This shows that $\forall^{\text{cl}} a,b,c\ \exists!P\ a,b,c \in P$.

(ii)

Consider any contralinear points $a,b,c$ and any planes $P,Q$ such that $P
\apart Q$.

\ind By axiom~1.5, choose a plane $R$ such that $a,b,c \in R$.

\ind Since $P \apart Q$, we have $P \apart R \OR R \apart Q$. (1).

\ind Suppose $P \apart R$.

\iind Then by axiom~1.6 (applied to $R$ and $P$) $a;b;c \out P$.

\ind This shows that $P \apart R \imp a;b;c \out P$. (2)

\ind Suppose $R \apart Q$.

\iind Then by axiom~1.6 (applied to $R$ and $Q$) $a;b;c \out Q$.

\ind This shows that $R \apart Q \imp a;b;c \out Q$. (3)

\ind From (1), (2) and (3), $a;b;c \out P;Q$.

This shows that $\forall^{\text{cl}} a,b,c\ \forall^\# P,Q\ a;b;c \out P;Q$.
\qed }

\defn For any contralinear points $a,b,c$, the unique plane $P$ such that $a,b,c
\in P$ (given by theorem~1.7(i)) is known as $abc$.

\theorem 1.8.

\item{(i)} $\forall^\text{cl} a,b,c\ \forall P\ (abc \apart P \iff a;b;c \out
P)$

\item{(ii)} $\forall^\text{cl} a,b,c\ \forall^\text{cl} d,e,f\ (abc \apart
def \imp a \apart d \OR b \apart e \OR c \apart f)$

\indentedlayout{

\proof

(i)

Consider any contralinear points $a,b,c$ and any plane $P$.

\ind If $abc \apart P$ then by axiom~1.6 $a;b;c \out P$.

\ind If $a;b;c \out P$ then by theorem~1.1(iii) $abc \apart P$.

This shows that $\forall^\text{cl} a,b,c\ \forall P\ (abc \apart P \iff a;b;c
\out P)$.

\medbreak

(ii)

Consider any contralinear points $a,b,c$ and any contralinear points $d,e,f$,
such that $abc \apart def$.

\ind By part~(i) $a;b;c \out def$.

\ind If $a \out def$ then $a \apart d \OR d \out def$, i.e., $a \apart d$.

\ind If $b \out def$ then $b \apart e \OR e \out def$, i.e., $b \apart e$.

\ind If $c \out def$ then $c \apart f \OR f \out def$, i.e., $c \apart f$.

\ind Thus $a \apart d \OR b \apart e \OR c \apart f$.

This shows that $\forall^\text{cl} a,b,c\ \forall^\text{cl} d,e,f\ (abc \apart
def \imp a \apart d \OR b \apart e \OR c \apart f)$. \qed }

\subhead{1.4. A line lying in or out of a plane}

\defn We say that a line $l$ \i{lies in} a plane $P$, or $P$ \i{contains} $l$,
or $l \liesin P$ or $P \contains l$, iff any of the following equivalent
conditions holds.

\item{(a)} $\exists^\# a,b\ a,b \in l,P$

\item{(b)} $\forall a\from l\ a \in P$

\item{(c)} $\forall a\out P\ a \out l$

\theorem 1.9. The three conditions in the definition of $l$ \i{lies in} $P$ are
equivalent.

\indentedlayout{

\proof Consider any line $l$ and plane $P$.

\under{(a)$\imp$(c)}
Suppose (a): $\exists^\# a,b\ a,b \in l,P$.

\ind Choose two such points, $a$ and $b$. Thus $a \apart b$ and $a,b \in l,P$.

\ind By axiom~1.9, $\forall c\out P\ c \out l$, i.e., (c).

This shows that (a)$\imp$(c).

\under{(c)$\imp$(b)} is immediate.

\under{(b)$\imp$(a)}

Suppose (b): $\forall a\from l\ a \in P$.

\ind By axiom~1.4, choose two points $a,b\from l$ such that $a \apart b$.

\ind Then by (b) $a,b\in P$.

\ind This shows $\exists^\# a,b\ a,b \in l,P$, i.e., (a).

This shows that (b)$\imp$(a). \qed }

\theorem 1.10.

\item{(i)} $\forall a\ \exists b\ a \apart b$

\item{(ii)} $\forall P\ \forall a\ \exists b\from P\ a \apart b$

\item{(iii)} $\forall a\ \exists l\ a \out l$

\item{(iv)} $\forall P\ \forall a\ \exists l\liesin P\ a \out l$

\item{(v)} $\forall a\ \exists^\# l,m\ a \in l,m$

\item{(vi)} $\forall P\ \forall a\from P\ \exists^\#l,m\ (a \in l,m \and l,m
\liesin P)$

\indentedlayout{

\proof

(i)

Consider any point $a$.

\ind By axiom~1.10, choose contralinear points $c,d,e$.

\ind Then $c \apart d$,

\ind so $c \apart a \OR a \apart d$,

\ind so, choosing $b$ as $c$ or $d$, we have $\exists b\ a \apart b$.

This shows that $\forall a\ \exists b\ a \apart b$.

\medbreak

(ii)

Consider any plane $P$ and any point $a$.

\ind By axiom~1.7 choose contralinear points $c,d,e,\from P$.

\ind Then $c \apart d$,

\ind so $c \apart a \OR a \apart d$,

\ind so, taking $b$ as $c$ or $d$, we have $\exists b\from P\ a \apart b$.

This shows that $\forall P\ \forall a\ \exists b\from P\ a \apart b$.

\medbreak

(iii)

Consider any point $a$.

\ind By axiom~1.10, choose contralinear points $b,c,d$.

\ind Then $\apart\!(b,c,d)$.

\ind so $b \apart a \OR a \apart c$. (1)

\ind Suppose $b \apart a$.

\iind Now, $c \in bc$ but $c \out bd$, so $bc \apart bd$.

\iind so, applying theorem~1.2(ii) to $b,a$ and $bc,bd$ gives $b;a \out bc;bd$,

\iind so in fact $a \out bc;bd$,

\iind so $\exists l\ a \out l$.

\ind This shows that $b \apart a \imp \exists l\ a \out l$. (2)

\ind Similarly $a \apart c \imp \exists l\ a \out l$. (3)

\ind By (1), (2) and (3), $\exists l\ a \out l$.

This shows that $\forall a\ \exists l\ a \out l$.

\medbreak

(iv)

Consider any plane $P$ and any point $a$.

\ind By axiom~1.7 choose points $b,c,d\from P$ such that $b,c,d$ are
contralinear.

\ind Then $\apart\!(b,c,d)$.

\ind Since $b \apart c$ we have $b \apart a \OR a \apart c$.~(1)

\ind Suppose $b \apart a$.

\iind Now, $d \in bd$ and $d \out bc$,

\iind so $bd \apart bc$,

\iind so by theorem~1.2(ii) $a;b \out bd;bc$,

\iind but $b \in bd,bc$, so $a \out bd;bc$,

\iind so choose $l$ as $bd$ or $bc$, such that $a \out l$.

\iind In either case, $l \liesin P$.

\iind Thus $\exists l\liesin P\ a \out l$.

\ind This shows that $b \apart a \imp \exists l\liesin P\ a \out l$.~(2)

\ind Similarly, $a \apart c \imp \exists l\liesin P\ a \out l$.~(3)

\ind By (1), (2) and (3), $\exists l\liesin P\ a \out l$.

This shows that $\forall P\ \forall a\ \exists l\liesin P\ a \out l$.

\medbreak

(v)

Consider any point $a$.

\ind By part~(i) choose a point $b$ such that $a \apart b$.

\ind By theorem~1.4(iii) choose a point $c$ such that $c \out ab$.

\ind Then $c \apart a$ and by axiom~1.1 $ab \apart ac$.

\ind Thus $\exists^\# l,m\ a \in l,m$.

This shows that $\forall a\ \exists^\# l,m\ a \in l,m$.

\medbreak

(vi)

Consider any plane $P$ and any point $a\from P$.

\ind By axiom~1.7 choose contralinear points $b,c,d\from P$.

\ind By theorem~1.5(v) $a,b,c$ or $a,c,d$ or $a,b,d$ are contralinear.~(1)

\ind Suppose $a,b,c$ are contralinear.

\iind Choose a line $l \equiv ab$ and a line $m \equiv ac$,

\iind giving $a\in l,m$ and $l,m \liesin P$.

\iind Since $b \in l$ but $b \out m$, we have $l \apart m$.

\iind So $\exists^\#l,m\ (a \in l,m \and l,m \liesin P)$.

\ind This shows that $a,b,c$ contralinear\,$\imp \exists^\#l,m\ (a \in l,m \and
l,m \liesin P)$.~(2)

\ind Similarly, $a,c,d$ contralinear\,$\imp \exists^\#l,m\ (a \in l,m \and l,m
\liesin P)$~(3)

\ind and $a,b,d$ contralinear\,$\imp \exists^\#l,m\ (a \in l,m \and l,m \liesin
P)$.~(4)

\ind By (1), (2), (3) and (4), $\exists^\#l,m\ (a \in l,m \and l,m \liesin P)$.

This shows that $\forall P\ \forall a\from P\ \exists^\#l,m\ (a \in l,m \and l,m
\liesin P)$. \qed }

\theorem 1.11.

\item{(i)} $\forall l\ \forall a\ (a \out l \imp \exists!P \ (a \in P \and l
\liesin P))$

\item{(ii)} $\forall^\# l,m \ (\exists a\ a \in l,m \imp \exists!P\
l,m \liesin P)$

\indentedlayout{

\proof

(i)

Consider any line $l$ and point $a$ such that $a \out l$.

\ind By axiom~1.4, choose points $b,c$ such that $b \apart c$ and $b,c \in l$.

\ind Then $l=bc$, by theorem~1.2(i),

\ind so $a \out bc$,

\ind so $a,b,c$ are contralinear,

\ind so by theorem~1.7(i) $\exists!P\ a,b,c \in P$. (1)

\ind Consider any plane $P$.

\iind Suppose $b,c \in P$.

\iiind Then we know $b \apart c$ and $b,c \in l,P$,

\iiind so $l \liesin P$.

\iind This shows that $b,c \in P \imp l \liesin P$.

\iind Conversely, suppose $l \liesin P$.

\iiind Then $\forall a\from l\ a \in P$,

\iiind so $b,c \in P$.

\iind This shows that $l \liesin P \imp b,c \in P$.

\ind This shows that $\forall P\ (b,c \in P \iff l \liesin P)$.

\ind From this and (1), $\exists!P\ (a\in P \and l \liesin P)$.

This shows that $\forall l\ \forall a\ (a \out l \imp \exists!P\ (a\in P \and l
\liesin P))$.

\medbreak

(ii)

Consider any lines $l,m$ such that $l\apart m$ and $\exists a\ a \in l,m$.

\ind Choose a point $a \in l,m$.

\ind By theorem~1.4(i), choose a point $b \in m$ such that $b \apart a$.

\ind Then, since $a,b \in m$, axiom~1.3 gives $a;b \out l$,

\ind but $a \in l$, so $b \out l$,

\ind so by part~(i) $\exists!P\ (l \liesin P \and b \in P)$. (2)

\ind Consider any plane $P$.

\iind Suppose $l \liesin P$ and $b \in P$.

\iiind We know $a \in l \liesin P$, so $a \in P$.

\iiind Since $a \apart b$ and $a,b \in m,P$, this gives $m \liesin P$.

\iind This shows that $l \liesin P \and b \in P \imp l,m \liesin P$.

\iind Conversely, suppose $l,m \liesin P$.

\iiind Then $b \in m \liesin P$, so $b \in P$.

\iind This shows that $l,m \liesin P \imp l \liesin P \and b \in P$.

\ind This shows that $\forall P\ (l \liesin P \and b \in P \iff l,m \liesin
P)$.

\ind By this and (2), $\exists!P\ l,m \liesin P$.

This shows that $\forall^\#l,m\ (\exists a\ a \in l,m \imp\exists!P\ l,m \liesin
P)$. \qed }

\defn We say that a line $l$ \i{lies out of} a plane $P$, or $l \liesout P$,
iff either of the following equivalent conditions holds.

\item{(a)} $\exists a\from l\ a \out P$

\item{(b)} $\forall^\# a,b \from l\ a;b \out P$

\theorem 1.12. The two conditions for $l\liesout P$ are equivalent.

\indentedlayout{

\proof Consider any line $l$ and plane $P$.

\under{(a)$\imp$(b)}

Assume (a), i.e., $\exists a\from l\ a \out P$.

\ind Choose a point $c \from l$ such that $c \out P$.

\ind By theorem~1.4(ii) choose a point $d \from P$ such that $d \out l$.

\ind Consider any points $a,b \from l$ such that $a \apart b$.

\iind Then $a,b,d$ are contralinear.

\iind Now, $c \in l \liesin abd$ but $c \out P$, so $abd \apart P$,

\iind so by axiom~1.6 $a;b;d \out P$,

\iind but in fact $d \in P$ so $a;b \out P$.

\ind This shows that $\forall^\# a,b \from l\ a;b \out P$, i.e., (b).

This shows that (a)$\imp$(b).

\smallbreak

\under{(b)$\imp$(a)}

Assume (b), i.e., $\forall^\# a,b \from l\ a;b \out P$.

\ind By axiom~1.4 choose points $a,b\from l$ such that $a \apart b$.

\ind Then by hypothesis $a;b \out P$.

\ind Taking $c$ as $a$ or $b$, we have $\exists c\from l\ c\out P$, i.e., (a).

This shows that (b)$\imp$(a). \qed }

\theorem 1.13. The relations $\liesin$ and $\liesout$ are a conjugate pair,
provided that for condition~(b) we assume $\forall l\ \exists^\# a,b,c\ a,b,c\in
l$. Even without this hypothesis we have

\item{(b$'$)} $\forall l,m\ \forall P\ (l \liesout P \and l=m \imp m \liesout
P)$

\item{(b$''$)} $\forall l,m\ \forall P\ (l \liesout P \and m \liesin P \imp l
\apart m)$

\medskip\f
(Note that the hypothesis $\forall l\ \exists^\# a,b,c\ a,b,c\in l$ does not
hold for all incidence geometries but it holds for all incidence-order
geometries; see theorem~2.7(i) below.)

\indentedlayout{

\proof There are three conditions to check.

(a) \under{$\forall l\ \forall P\ (\NOT l \liesout P \iff l \liesin P)$}

Consider any line $l$ and plane $P$.

\ind Then $\NOT l \liesout P$ iff $\NOT\exists a\from l\ a \out P$ iff
$\forall a\from l\ a \in P$ iff $l \liesin P$.

This shows that $\forall l\ \forall P\ (\NOT l \liesout P \iff l \liesin P)$.

\medbreak

(b) \under{$\forall l,m\ \forall P\ (l \liesout P \imp l \apart m \OR m
\liesout P)$\quad(assuming $\forall l\ \exists^\# a,b,c\ a,b,c\in l$)}

Consider any lines $l,m$ and plane $P$ such that $l \liesout P$.

\ind Choose a point $a\from l$ such that $a \out P$.

\ind By theorem~1.4(ii) choose a point $d_1\from P$ such that $d_1 \out m$.

\ind By axiom~1.7 choose contralinear points $e_1,e_2,e_3 \from P$.

\ind Then $\apart\!(e_1,e_2,e_3)$,

\ind so by theorem~0.3 choose $e$ as one of $e_1,e_2,e_3$ such that $e \apart
d_1$.

\ind Then $e \in P$, and $d_1e \liesin P$.

\ind By the hypothesis $\forall l\ \exists^\# a,b,c\ a,b,c \in l$, choose
separate points $f_1,f_2,f_3\from d_1e$.

\ind By theorem~0.3 choose $f$ as one of $f_1,f_2,f_3$ such that $f \apart
d_1,e$.

\ind Then $f \in d_1e \liesin P$.

\ind Now, since $d_1 \in d_1e$ but $d_1 \out m$, we have $d_1e \apart m$,

\ind and since $e,f \in d_1e$ axiom~1.3 gives $e;f \out m$,

\ind so choose $d_2$ as one of $e,f$ such that $d_2 \out m$.

\ind To summarise, we now have $d_1,d_2 \in P$ and $d_1 \apart d_2$ and
$d_1,d_2 \out m$.

\ind We know $a \in l$ but $a \out P \supset d_1d_2$,

\ind so $l \apart d_1d_2$,

\ind so $d_1;d_2 \out l$,

\ind so choose $d$ as one of $d_1,d_2$ such that $d \out l$.

\ind This gives $d \in P$ and $d \out l,m$.

\ind Since $d \out l$, use theorem~1.11(i) to choose the unique plane $Q$ such
that $d \in Q$ and $l \liesin Q$.

\ind We know $a \in l \liesin Q$ but $a \out P$, so $Q \apart P$.

\ind Choose points $b,c\from m$ such that $b \apart c$.

\ind We know $d \out m$, so $b,c,d$ are contralinear.

\ind so by theorem~1.7(ii) $b;c;d \out Q;P$,

\ind but in fact $d \in P,Q$, so $b;c \out Q;P$.

\ind If $b;c \out Q$ then $b;c \out l$ so $l \apart m$.

\ind If $b;c \out P$ then $m \liesout P$.

\ind Thus $l \apart m \OR m \liesout P$.

This shows that $\forall l,m\ \forall P\ (l \liesout P \imp l \apart m \OR m
\liesout P)$.

\medbreak

(b$'$) \under{$\forall l,m\ \forall P\ (l \liesout P \and l=m \imp m \liesout
P)$}

Consider any lines $l,m$ and any plane $P$ such that $l \liesout P$ and $l=m$.

\ind Choose a point $a\in l$ such that $a \out P$.

\ind Since $l=m$ this gives $a \in m$,

\ind so $m \liesout P$.

This shows that $\forall l,m\ \forall P\ (l \liesout P \and l=m\imp m \liesout
P)$.

\medbreak

(b$''$) \under{$\forall l,m\ \forall P\ (l \liesout P \and m \liesin P \imp l \apart
m)$}

Consider any lines $l,m$ and any plane $P$ such that $l \liesout P$ and $m
\liesin P$.

\ind Choose a point $a\in l$ such that $a \out P$.

\ind Since $m \liesin P$ this gives $a \out m$,

\ind so $l \apart m$.

This shows that $\forall l,m\ \forall P\ (l \liesout P \and m \liesin P \imp l
\apart m)$.

\medbreak

(c) \under{$\forall l\ \forall P,Q\ (l \liesout Q \imp l \liesout P \OR P
\apart Q)$}

Consider any line $l$ and planes $P,Q$ such that $l \liesout Q$.

\ind Choose $a\from l$ such that $a \out Q$.

\ind Then $a \out P \OR P \apart Q$,

\ind so $l \liesout P \OR P \apart Q$.

This shows that $\forall l\ \forall P,Q\ (l \liesout Q \imp l \liesout P \OR P
\apart Q)$. \qed }

\theorem 1.14.

\item{(i)} $\forall l\ \forall a,b,c\from l\ \forall m\ (a \apart c \and b \out
m \imp a;c \out m)$

\item{(ii)} $\forall l\ \forall a,b,c\from l\ \forall P\ (a \apart c \and b \out
P \imp a;c \out P)$

\indentedlayout{

\proof

(i)

Consider any line $l$, any points $a,b,c\from l$ such that $a \apart c$, and any
line $m$ such that $b \out m$.

\ind Since $b \in l$ and $b \out m$, we have $l \apart m$,

\ind so by axiom~1.2 $a;c \out m$.

This shows that $\forall l\ \forall a,b,c\from l\ \forall m\ (a \apart c \and b
\out m \imp a;c \out m)$.

\medbreak

(ii)

Consider any line $l$, any points $a,b,c\from l$ such that $a \apart c$, and any
plane $P$ such that $b \out P$.

\ind Since $b \in l$ and $b \out P$, we have $l \liesout P$,

\ind so $a;c \out P$.

This shows that $\forall l\ \forall a,b,c\from l\ \forall P\ (a \apart c \and b
\out P \imp a;c \out P)$. \qed }

\subhead{1.5. Coplanarity and contraplanarity}

\defn Points $a,b,c,d$ are \i{coplanar} iff $\exists P\ a,b,c,d \in P$.

\defn Points $a,b,c,d$ are \i{contraplanar} iff any of the following equivalent
conditions holds.

\item{(a)} $\forall P\ a;b;c;d \out P$

\item{(b)} $(a,b,c \cl) \AND d \out abc$

\item{(c)} $(b,c,d \cl) \AND a \out bcd$

\item{(d)} $(c,d,a \cl) \AND b \out cda$

\item{(e)} $(d,a,b \cl) \AND c \out dab$

\medskip\f
The quantifiers \ic{$\forall^\text{cp}a,b,c,d$} and
\ic{$\exists^\text{cp}a,b,c,d$} mean \ic{for any contraplanar points $a,b,c,d$}
and \ic{there exist contraplanar points $a,b,c,d$}.

\theorem 1.15. For any points $a,b,c,d$,

\item{(i)} the five conditions for $a,b,c,d$ to be contraplanar are equivalent

\item{(ii)} $(a,b,c,d \cp) \imp \apart\!(a,b,c,d)$

\item{(iii)} $(a,b,c,d \text{ coplanar}) \imp \NOT(a,b,c,d \cp)$

\item{(iv)} $(a,b,c \cl \OR b,c,d \cl \OR c,d,a \cl \OR \newline
d,a,b \cl) \and \NOT(a,b,c,d \cp) \imp (a,b,c,d \text{ coplanar})$

\item{(v)} $(a,b,c,d \cp) \imp \forall e\ ((a,b,c,e \cp) \OR \newline
(a,b,d,e \cp) \OR (a,c,d,e \cp) \OR (b,c,d,e \cp))$

\indentedlayout{

\proof Consider any points $a,b,c,d$.

(i)

\under{(a)$\imp$(b)$\and$(c)$\and$(d)$\and$(e)}

Assume condition~(a).

\ind By theorem~1.10(i) choose a point $e \apart a$.

\ind Choose the line $l \equiv ae$.

\ind By theorem~1.4(iii), choose a point $f \out l$.

\ind Then $a,e,f$ are contralinear.

\ind Applying condition~(a) to the plane $aef$ gives $a;b;c;d \out aef$,

\ind but in fact $a \in aef$, so $b;c;d \out aef$,

\ind so $a \apart b;c;d$. (1)

\ind Suppose $a \apart b$.

\iind Choose the line $m \equiv ab$.

\iind By theorem~1.4(iii) choose a point $g \out m$.

\iind Then $a,b,g$ are contralinear.

\iind Applying condition~(a) to the plane $abg$ gives $a;b;c;d \out abg$,

\iind but $a,b \in abg$, so $c;d \out abg$.

\iind so, since $m \liesin abg$, $c;d \out m$. (2)

\iind Suppose $c \out m$.

\iiind Then $a,b,c$ are contralinear.

\iind This shows that $c \out m \imp (a,b,c \cl)$. (3)

\iind Suppose $d \out m$.

\iiind Then $a,b,d$ are contralinear.

\iiind Applying condition~(a) to the plane $abd$ gives $a;b;c;d \out abd$,

\iiind but $a,b,d \in abd$, so $c \out abd$.

\iiind so, since $m \liesin abd$, $c \out m$,

\iiind so $a,b,c$ are contralinear.

\iind This shows that $d \out m \imp (a,b,c \cl)$. (4)

\iind By (2), (3) and (4), $a,b,c$ are contralinear. (5)

\iind Applying condition~(a) to the plane $abc$ gives $a;b;c;d \out abc$,

\iind but $a,b,c \in abc$, so $d \out abc$. (6)

\iind Then, since $m \liesin abc$, $d \out m$,

\iind so $a,b,d$ are contralinear. (7)

\iind Applying condition~(a) to the plane $abd$ gives $a;b;c;d \out abd$,

\iind but $a,b,d \in abd$, so $c \out abd$. (8)

\iind Then, since $a \apart d$ and $ad \liesin abd$, $c \out ad$,

\iind so $a,c,d$ are contralinear. (9)

\iind Applying condition~(a) to the plane $acd$ gives $a;b;c;d \out acd$,

\iind but $a,c,d \in acd$, so $b \out acd$. (10)

\iind Since $c \apart d$ and $cd \liesin acd$, $b \out cd$,

\iind so $b,c,d$ are contralinear. (11)

\iind Applying condition~(a) to the plane $bcd$ gives $a;b;c;d \out bcd$,

\iind but $b,c,d \in bcd$, so $a \out bcd$. (12)

\iind (5) and (6) give us condition~(b).

\iind (7) and (8) give us condition~(e).

\iind (9) and (10) give us condition~(d).

\iind (11) and (12) give us condition~(c).

\ind This shows that $a \apart b \imp \text{conditions~(b),(c),(d),(e)}$.

\ind By permuting the variables,
$a \apart c \imp \text{conditions~(b),(c),(d),(e)}$

\ind and $a \apart d \imp \text{conditions~(b),(c),(d),(e)}$.

\ind So, with the help of (1), we have conditions~(b),(c),(d),(e).

This shows that (a)$\imp$(b)$\and$(c)$\and$(d)$\and$(e).

\smallbreak

\under{(b)$\imp$(a)}

Assume condition~(b), i.e., $a,b,c$ are contralinear and $d \out abc$.

\ind Then, since $a \apart b$ and $ab \liesin abc$, $d \out ab$,

\ind so $a,b,d$ are contralinear.

\ind Since $d \in abd$ and $d \out abc$, $abd \apart abc$.

\ind Consider any plane $P$.

\iind Then $abd \apart P \OR P \apart abc$.

\iind By theorem~1.8(i), $abd \apart P \imp a;b;d \out P$
and $P \apart abc \imp a;b;c \out P$.

\iind Thus $a;b;c;d \out P$.

\ind This shows that $\forall P\ a;b;c;d \out P$, i.e., condition~(a).

This shows that (b)$\imp$(a).

\smallbreak

\under{(c)$\imp$(a), (d)$\imp$(a) and (e)$\imp$(a)} follow from
(b)$\imp$(a) by permuting the variables.

\smallbreak

This completes the proof of the equivalence of the conditions~(a)--(e).

\medbreak

(ii) follows immediately from the conditions (b)--(e).

\medbreak

(iii)

Assume $a,b,c,d$ are coplanar.

\ind Choose a plane $P$ such that $a,b,c,d \in P$.

\ind Assume $a,b,c,d$ are also contraplanar.

\iind Then $a;b;c;d \out P$,

\iind contradicting $a,b,c,d \in P$.

\ind This shows that $\NOT(a,b,c,d \text{ contraplanar})$.

This shows that $(a,b,c,d \text{ coplanar}) \imp \NOT(a,b,c,d \text{
contraplanar})$.

\medbreak

(iv)

Assume that $a,b,c$ are contralinear and $a,b,c,d$ are not contraplanar.

\ind Suppose $d \out abc$.

\iind Then $a,b,c,d$ are contraplanar,

\iind contrary to hypothesis.

\ind This shows that $d \in abc$,

\ind so $a,b,c,d$ are coplanar.

This shows that $(a,b,c \cl) \and \NOT(a,b,c,d \text{ contraplanar}) \imp
(a,b,c,d \text{ coplanar})$.

By permuting the variables,

$(b,c,d \cl) \and \NOT(a,b,c,d \text{ contraplanar}) \imp (a,b,c,d \text{
coplanar})$

and $(c,d,a\cl) \and \NOT(a,b,c,d \text{ contraplanar}) \imp (a,b,c,d \text{
coplanar})$

and $(d,a,b \cl) \and \NOT(a,b,c,d \text{ contraplanar}) \imp (a,b,c,d \text{
coplanar})$.

Hence $(a,b,c \cl \OR b,c,d \cl \OR c,d,a \cl \OR d,a,b \cl) \and \NOT(a,b,c,d
\text{ contraplanar}) \imp (a,b,c,d \text{ coplanar})$.

\medbreak

(v)

Suppose $a,b,c,d$ are contraplanar.

\ind Then $a,b,c$ and $a,c,d$ and $b,c,d$ are contralinear.

\ind Consider any point $e$.

\iind Since $a,b,c$ are contralinear, by theorem~1.5(v) $a,b,e$ or $a,c,e$ or
$b,c,e$ are contralinear.~(1)

\iind Suppose $a,b,e$ are contralinear.

\iiind Since $d \out abc$, we have $abc \apart abd$,

\iiind so by theorem~1.7(ii) $a;b;e \out abc;abd$,

\iiind which simplifies to $e \out abc;abd$.

\iind This shows that $a,b,e \cl \imp e \out abc;abd$.~(2)

\iind Similarly $a,c,e \cl \imp e \out abc;acd$,~(3)

\iind and $b,c,e \cl \imp e \out abc;bcd$. ~(4)

\iind By (1), (2), (3) and (4), $e \out abc;abd;acd;bcd$,

\iind so $(a,b,c,e \cp) \OR (a,b,d,e \cp) \OR (a,c,d,e \cp) \OR (b,c,d,e \cp)$.

\ind This shows that $\forall e\ (a,b,c,e \cp) \OR (a,b,d,e \cp) \OR
(a,c,d,e \cp) \OR (b,c,d,e \cp)$.

This shows that $(a,b,c,d \cp) \imp \forall e\ (a,b,c,e \cp) \OR (a,b,d,e \cp)
\OR (a,c,d,e \cp) \OR (b,c,d,e \cp)$. \qed }

\theorem 1.16.

\item{(i)} $\forall a,b\ (a \apart b \iff \exists l\ (a \in l \and b \out l))$

\item{(ii)} $\forall a,b\ (a \apart b \iff \exists P\ (a \in P \and b \out P))$

\indentedlayout{

\proof

(i)

Consider any points $a,b$.

\ind If $\exists l\ (a \in l \and b \out l)$ then by axiom~1.1 $a \apart b$.

\ind Suppose $a \apart b$.

\iind By theorem~1.4(iii) choose a point $c \out ab$.

\iind Then by theorem~1.5(i) $b \out ac$,

\iind so $\exists l\ (a \in l \and b \out l)$.

\ind This shows that $a \apart b \imp \exists l\ (a \in l \and b \out l)$.

\ind Thus $a \apart b \iff \exists l\ (a \in l \and b \out l)$.

This shows that $\forall a,b\ (a \apart b \iff \exists l\ (a \in l \and b \out
l))$.

\medskip

(ii)

Consider any points $a,b$.

\ind If $\exists P\ (a \in P \and b \out P)$ then by axiom~1.1 $a \apart b$.

\ind Suppose $a \apart b$.

\iind By theorem~1.4(iii) choose a point $c \out ab$.

\iind By theorem~1.4(iv) choose a point $d \out abc$.

\iind Then by theorem~1.15(i) $b \out acd$,

\iind so $\exists P\ (a \in P \and b \out P)$.

\ind This shows that $a \apart b \imp \exists P\ (a \in P \and b \out P)$.

\ind Thus $a \apart b \iff \exists P\ (a \in P \and b \out P)$.

This shows that $\forall a,b\ (a \apart b \iff \exists P\ (a \in P \and b \out
P))$. \qed }

\theorem 1.17.

\item{(i)} $\exists a,b,c,d\ \apart\!(a,b,c,d)$

\item{(ii)} $\exists l_1,l_2,l_3,l_4,l_5,l_6\ \apart\!(l_1,l_2,l_3,l_4,l_5,l_6)$

\item{(iii)} $\exists P,Q,R,S\ \apart\!(P,Q,R,S)$

\indentedlayout{

\proof

By axiom~1.11 choose contraplanar points $a,b,c,d$.

By theorem~1.15(ii), $\apart\!(a,b,c,d)$.

Also the point triples $a,b,c$ and $b,c,d$ and $c,d,a$ and $d,a,b$ are
contralinear.

(i)

This immediately gives $\exists a,b,c,d\ \apart\!(a,b,c,d)$.

\medbreak

(ii)

Define lines $l_1 \equiv ab$, $l_2 \equiv ac$, $l_3 \equiv ad$, $l_4 \equiv bc$,
$l_5 \equiv bd$ and $l_6 \equiv cd$.

Now $c \out ab$, so $l_1 \apart l_2,l_4,l_6$,

and similarly $\apart\!(l_1,l_2,l_3,l_4,l_5,l_6)$.

This shows that $\exists l_1,l_2,l_3,l_4,l_5,l_6\
\apart\!(l_1,l_2,l_3,l_4,l_5,l_6)$.

\medbreak

(iii)

Define planes $P \equiv abc$ and $Q \equiv bcd$ and $R \equiv cda$ and $S \equiv
dab$.

Now $d \out abc$, so $Q,R,S \apart P$,

and similarly $\apart\!(P,Q,R,S)$.

This shows that $\exists P,Q,R,S\ \apart\!(P,Q,R,S)$. \qed }

\subhead{1.6. Meeting lines and planes, and skew lines}

\defn Define three ternary relations:

$l \meets_a m$ (\ic{$l$ meets $m$ at $a$}) \ iff \ $l \apart m \and a \in l,m$ \
iff \ $\forall b\ (b \apart a \iff b \out l;m)$

$P \meets_a l$ (or $l \meets_a P$) (\ic{$P$ meets $l$ at $a$}) \ iff \ $l
\liesout P \and a \in P,l$ \ iff \ $\forall b\ (b \apart a \iff b \out P;l)$,

$P \meets_l Q$ (\ic{$P$ meets $Q$ at $l$}) \ iff \ $P \apart Q \and l \liesin
P,Q$ \ iff \ $\forall b\ (b \out l \iff b \out P;Q)$.

\defn Define three binary relations:

$l \meets m$ (\ic{$l$ meets $m$}) \ iff \ $\exists a\ l \meets_a m$ \ iff \
$\exists!a\ l \meets_a m$ \ iff \ $l \apart m \and \exists a\ a \in l,m$,

$P \meets l$ (or $l \meets P$) (\ic{$P$ meets $l$}) \ iff \ $\exists a\ P
\meets_a l$ \ iff \ $\exists!a\ P \meets_a l$ \ iff \ $l \liesout P \and \exists
a\ a \in P,l$,

$P \meets Q$ (\ic{$P$ meets $Q$}) \ iff \ $\exists l\ P \meets_l Q$ \ iff \
$\exists!l\ P \meets_l Q$ \ iff \ $P \apart Q \and \exists a\ a \in P,Q$.

\theorem 1.18.

\item{(i)} The versions of these definitions are equivalent.

\item{(ii)} $\forall P\ \forall l\ (l \not\liesin P \imp \exists^{\le 1} a\
a \in P,l)$

\indentedlayout{

\proof

(i)

Consider any lines $l,m$ and any point $a$.

\ind Suppose $l \apart m$ and $a \in l,m$.

\iind Consider any point $b$.

\iiind Suppose $b \apart a$.

\iiiind By theorem~1.2(ii) $a;b \out l;m$,

\iiiind and since $a \in l,m$ this implies $b \out l;m$.

\iiind This shows that $b \apart a \imp b \out l;m$.

\iiind Suppose $b \out l;m$.

\iiiind Since $a \in l,m$ this implies $b \apart a$.

\iiind This shows that $b \out l;m \imp b \apart a$.

\iind This shows that $\forall b\ (b \apart a \iff b \out l;m)$.

\ind This shows that $l \apart m \and a \in l,m \imp \forall b\ (b \apart a
\iff b \out l;m)$.

\ind Conversely suppose $\forall b\ (b \apart a \iff b \out l;m)$.

\iind Then $\NOT\, (a \out l;m)$, i.e., $a \in l,m$.

\iind By theorem~1.4(i) choose a point $b\from l$ such that $b \apart a$.

\iind Then $b \out m$,

\iind so $l \apart m$.

\ind This shows that $\forall b\ (b \apart a \iff b \out l;m) \imp l \apart m
\and a \in l,m$.

This shows that the two definitions of $l \meets_a m$ are equivalent.

\medbreak

Consider any planes $P,Q$ and any line $l$.

\ind Suppose $P \apart Q$ and $l \liesin P,Q$.

\iind The hypothesis $l\liesin P,Q$ means that $\forall b\out P;Q\ b \out l$.

\iind By axiom~1.4 choose separate points $a,c\from l$.

\iind Consider any point $b \out l$.

\iiind Then $a,b,c$ are contralinear,

\iiind so by theorem~1.7(ii) $a;b;c \out P;Q$,

\iiind but in fact $a,c \in l\liesin P,Q$, so $b \out P;Q$.

\iind This shows that $\forall b\out l\ b \out P;Q$.

\iind Thus $\forall b\ (b\out l \iff b\out P;Q)$,

\ind This shows that $P \apart Q \and l \liesin P,Q \imp \forall b\ (b
\out l \iff b \out P;Q)$.

\ind Conversely suppose $\forall b\ (b \out l \iff b \out P;Q)$.

\iind Then $l \liesin P,Q$.

\iind By theorem~1.4(ii) choose a point $b \from P$ such that $b \out l$.

\iind Then $b \out Q$,

\iind so $P \apart Q$.

\ind This shows that $\forall b\ (b \out l \iff b \out P;Q) \imp
P \apart Q \and l \liesin P,Q$.

This shows that the two definitions of $P \meets_l Q$ are equivalent.

\medbreak

Consider any plane $P$, any line $l$, and any point $a$.

\ind Suppose $l \liesout P$ and $a \in P,l$.

\iind By theorem~1.10(vi) choose separate lines $m,n$ such that $a \in m,n$ and
$m,n \liesin P$.

\iind Thus $m \meets_a n$.

\iind By theorem~1.13(b$''$), $l \apart m,n$,

\iind so by theorem~1.11(ii) choose the plane $Q$ such that $l,m \liesin Q$

\iind and similarly choose the plane $R$ such that $l,n \liesin R$.

\iind Since $l \liesout P$ and $l \liesin Q,R$, theorem~1.13 gives $P \apart
Q,R$.

\iind Since $m \liesin P,Q$ and $n \liesin P,R$, we have $P \meets_m Q$
and $P \meets_n R$.

\iind Consider any point $b$.

\iiind Suppose $b \apart a$.

\iiiind Since $m \meets_a n$, we have $b \out m;n$,

\iiiind so, since $P \meets_m Q$ and $P \meets_n R$, this implies $b \out
P;Q;R$,

\iiiind so, since $l \liesin Q,R$, this implies $b \out P;l$.

\iiind This shows that $b \apart a \imp b \out P;l$.

\iiind Conversely, since $a \in P,l$, we have $b \out P;l \imp b \apart a$.

\iiind Thus $b \apart a \iff b \out P;l$.

\iind This shows that $\forall b\ (b \apart a \iff b \out P;l)$.

\ind This shows that $l \liesout P \and a \in P,l \imp
\forall b\ (b \apart a \iff b \out P;l)$.

\ind Conversely suppose $\forall b\ (b \apart a \iff b \out P;l)$.

\iind Then $\NOT\, (a \out P;l)$, i.e., $a \in P,l$.

\iind By theorem~1.4(i) choose a point $b\from l$ such that $b \apart a$.

\iind Then $b \out P$,

\iind so $l \liesout P$.

\ind This shows that $\forall b\ (b \apart a \iff b \out P;l) \imp l \liesout P
\and a \in P,l$.

This shows that the two definitions of $P \meets_a l$ are equivalent.

\medbreak

Consider any lines $l,m$.

\ind The condition $\exists a\ l \meets_a m$ is immediately equivalent to $l
\apart m \and \exists a\ a \in l,m$.

\ind Consider any points $a,a'$ such that $l \meets_a m$ and $l \meets_{a'} m$.

\iind Then $\forall b\ (b \apart a \iff b \out l;m \iff b \apart a')$,

\iind so it is impossible that $a \apart a'$,

\iind so $a = a'$.

\ind Thus shows that $\exists^{\le1} a\ l \meets_a m$.

\ind Thus the conditions $\exists a\ l \meets_a m$ and
$\exists! a\ l \meets_a m$ are equivalent.

This shows that the three definitions of $l \meets m$ are equivalent.

\medbreak

Consider any plane $P$ and line $l$.

\ind The conditions $\exists a\ P \meets_a l$ and $l \liesout P \and \exists a\
a \in P,l$ are immediately equivalent.

\ind Consider any points $a,a'$ such that $P \meets_a l$ and $P \meets_{a'} l$.

\iind Then $\forall b\ (b \apart a \iff b \out P;l \iff b \apart a')$,

\iind so it is impossible that $a \apart a'$,

\iind so $a = a'$.

\ind This shows that $\exists^{\le1} a\ P \meets_a l$.

\ind Thus the conditions $\exists a\ P \meets_a l$ and $\exists!a\ P \meets_a
l$ are equivalent.

This shows that the three definitions of $P \meets l$ are equivalent.

\medbreak

Consider any planes $P,Q$.

\ind Suppose $\exists l\ P \meets_l Q$.

\iind Choose a line $l$ such that $P \meets_l Q$.

\iind Then $P \apart Q$.

\iind By axiom~1.4 choose a point $a \from l$.

\iind Then $a \in l \liesin P,Q$,

\iind so $\exists a\ a \in P,Q$.

\ind This shows that $\exists l\ P \meets_l Q \imp (P \apart Q \and
\exists a\ a \in P,Q)$.

\ind Conversely suppose $P \apart Q$ and $\exists a\ a \in P,Q$.

\iind Choose a point $a \in P,Q$.

\iind By axiom~1.8, choose a point $b$ such that $b \apart a$ and $b \in P,Q$.

\iind By axiom~1.9 $ab \liesin P,Q$,

\iind so $P \meets_{ab} Q$,

\iind so $\exists l\ P \meets_l Q$.

\ind This shows that $(P \apart Q \and \exists a\ a \in P,Q) \imp \exists l\
P \meets_l Q$.

\ind Consider any lines $l,l'$ such that $P \meets_l Q$ and $P \meets_{l'} Q$.

\iind Then $\forall b\ (b \out l \iff b \out P;Q \iff b \out l')$,

\iind so by theorem~1.1(ii) $l = l'$.

\ind This shows that $\exists^{\le1} l\ P \meets_l Q$.

\ind Thus the conditions $\exists l\ P \meets_l Q$ and $\exists!l\ P \meets_l
Q$ are equivalent.

This shows that three definitions of $P \meets Q$ are equivalent.

\medbreak

(ii)

Consider any plane $P$ and any line $l$ such that $l \not\liesin P$.

\ind Consider any points $a,b$ such that $a,b\in P,l$.

\iind Suppose $a \apart b$.

\iiind Then $l \liesin P$,

\iiind contradicting $l \not\liesin P$.

\iind This shows that $a = b$.

\ind This shows that $\exists^{\le1} a\ a\in P,l$.

This shows that $\forall P \ \forall l\ (l \not\liesin P \imp \exists^{\le1} a\
a\in P,l)$. \qed }

\theorem 1.19.

\item{(i)} $\forall l\ \forall a\from l\ \exists P\ P \meets_a l$

\item{(ii)} $\forall P\ \forall l\liesin P\ \exists Q\ P \meets_l Q$

\item{(iii)} $\forall P,Q\ \forall l\ (P \meets_l Q \imp
\forall m\ (m \apart l \iff m \liesout P;Q))$

\item{(iv)} $\forall l,m\ (l \meets m \imp \exists!P\ l,m \liesin P)$

\indentedlayout{

\proof

(i)

Consider any line $l$ and any point $a\from l$.

\ind By theorem~1.4(iii) choose a point $b \out l$.

\ind Then $a \apart b$ and $ab \apart l$, so $ab \meets_a l$.

\ind By theorem~1.11(i) choose the plane $Q$ such that $b \in Q$ and $l
\liesin Q$.

\ind Then $a \in l \liesin Q$, so $ab \liesin Q$.

\ind By theorem~1.4(iv) choose a point $c \out Q$.

\ind Then $c \out ab$,

\ind so choose the plane $P \equiv abc$.

\ind By theorem~1.4(i) choose a point $d \from l$ such that $a \apart d$.

\ind Thus $d \in l \liesin Q$ and $b \out l = ad$,

\ind and $c \out Q = abd$,

\ind so the points $a,b,c,d$ are contraplanar,

\ind so $d \out abc \equiv P$,

\ind so $l \liesout P$,

\ind so $P \meets_a l$.

\ind Thus $\exists P\ P \meets_a l$.

This shows that $\forall l\ \forall a\from l\ \exists P\ P \meets_a l$.

\medbreak

(ii)

Consider any plane $P$ and any line $l\liesin P$.

\ind By axiom~1.4 choose separate points $c,d \from l$.

\ind By theorem~1.4(iv) choose a point $a \out P$.

\ind Then $a \out l$,

\ind so $a,c,d$ are contralinear,

\ind so define the plane $Q \equiv acd$.

\ind Then $l \liesin Q$.

\ind Since $a \in Q$ and $a \out P$, we have $P \apart Q$,

\ind and since $l \liesin P,Q$ this gives $P \meets_l Q$.

This shows that $\forall P\ \forall l\liesin P\ \exists Q\ P \meets_l Q$.

\medbreak

(iii)

Consider any planes $P,Q$ and any line $l$ such that $P \meets_l Q$.

\ind Consider any line $m$.

\iind Suppose $m \apart l$.

\iiind By theorem~1.1(i) choose a point $a\from m$ such that $a \out l$.

\iiind Then $a \out P;Q$,

\iiind so $m \liesout P;Q$.

\iind This shows that $m \apart l \imp m \liesout P;Q$.

\iind Conversely suppose $m \liesout P;Q$.

\iiind Since $l \liesin P,Q$ theorem~1.13(b$''$) gives $m \apart l$.

\iind This shows that $m \liesout P;Q \imp m \apart l$.

\ind This shows that $\forall m\ (m \apart l \iff m \liesout P;Q)$.

This shows that $\forall P,Q\ \forall l\ (P \meets_l Q \imp \forall m\ (m \apart
l \iff m \liesout P;Q))$.

\medbreak

(iv)

Consider any lines $l,m$ such that $l \meets m$.

\ind Choose the point $a$ such that $l \meets_a m$.

\ind Choose a point $b \from l$ such that $b \apart a$, and a point $c \from
m$ such that $c \apart a$.

\ind Then $b \out m = ac$,

\ind so there is a plane $abc$, with $l = ab \liesin abc$ and $m = ac \liesin
abc$.

\ind Consider any plane $P$ such that $l,m \liesin P$.

\iind Then $a,b,c \in P$,

\iind so $abc = P$.

\ind This shows that $\forall P\ (l,m \liesin P \imp abc = P)$.

\ind Thus $\forall P\ (l,m \liesin P \iff abc = P)$;

\ind i.e., $\exists!P\ l,m \liesin P$.

This shows that $\forall l,m\ (l \meets m \imp \exists!P\ l,m \liesin P)$. \qed
}

\defn For any lines $l,m$, $l$ is \i{skew} to $m$, or $l \skew m$, iff any of
the following equivalent conditions holds.

\item{(a)} $\exists^\#a,b\from l\ \exists^\#c,d\from m\ (a,b,c,d \text{
contraplanar})$

\item{(b)} $\forall ^\#a,b\from l\ \forall ^\#c,d\from m\ (a,b,c,d \text{
contraplanar})$

\item{(c)} $\forall P\ l;m \liesout P$

\theorem 1.20.

\item{(i)} The three conditions for skewness are equivalent

\item{(ii)} $\forall l\ \exists m\ l \skew m$

\item{(iii)} $\forall l,m\ (l\skew m \imp \forall a\ a \out l;m)$

\indentedlayout{

\proof

(i) Consider any lines $l,m$.

\under{(b)$\imp$(a)} is immediate, using axiom~1.4.

\under{(a)$\imp$(c)}

Assume (a).

\ind Choose separate points $a,b\from l$ and separate $c,d\from m$ such that
$a,b,c,d$ are contraplanar.

\ind Consider any plane $P$.

\iind Since $a,b,c,d$ are contraplanar we have $a;b;d;c \out P$.

\iind If $a;b \out P$ then $l \liesout P$.

\iind If $c;d \out P$ then $m \liesout P$.

\iind Thus $l;m \liesout P$.

\ind This shows that $\forall P\ l;m \liesout P$, i.e., (c).

This shows that (a)$\imp$(c).

\under{(c)$\imp$(b)}

Assume (c).

\ind Consider any separate points $a,b\from l$ and any separate points
$c,d\from m$.

\iind Consider any plane $P$.

\iiind By (c), $l;m \liesout P$.

\iiind If $l \liesout P$ then $a;b \out P$.

\iiind If $m \liesout P$ then $c;d \out P$.

\iiind Thus $a;b;c;d \out P$.

\iind This shows that $\forall P\ a;b;c;d \out P$,

\iind i.e., $a,b,c,d$ are contraplanar.

\ind This shows that $\forall^\#a,b\from l\ \forall^\#c,d\from m\
(a,b,c,d \text{ contraplanar})$, i.e., (b).

This shows that (c)$\imp$(b).

\smallskip

This completes the proof that (a), (b) and (c) are equivalent.

\medbreak

(ii)

Consider any line $l$.

\ind By axiom~1.4 choose separate points $a,b\from l$.

\ind By theorem~1.4(iii) choose a point $c \out l$.

\ind Then $a,b,c$ are contralinear.

\ind By theorem~1.4(iv) choose a point $d \out abc$.

\ind Then $a,b,c,d$ are contraplanar,

\ind so, choosing the line $m=cd$, we have $l \skew m$.

This shows that $\forall l\ \exists m\ l \skew m$.

\medbreak

(iii)

Consider any skew lines $l,m$ and any point $a$.

\ind Choose separate points $b,c\from l$ and separate points $d,e \from m$
such that $b,c,d,e$ are contraplanar.

\ind Since $d \apart e$ we have $d \apart a \OR a \apart e$.

\ind Suppose $d \apart a$.

\iind Now $b,c,d$ are contralinear and $e \out bcd$,

\iind so $de \liesout bcd$, so $bcd \meets_d de$,

\iind so $a \out bcd; de$,

\iind so $a \out bc; de$,

\iind i.e., $a \out l;m$.

\ind This shows that $d \apart a \imp a \out l;m$.

\ind Similarly $a \apart e \imp a \out l;m$.

\ind This in both cases $a \out l;m$.

This shows that $\forall l,m\ (l\skew m \imp \forall a\ a \out l;m)$.\qed }

\subhead{1.7. The closest-point hypotheses}
The idea of the closest-point hypotheses is that, given a line $l$ and a point
$a$, there is a point $b$ of $l$ that is \ic{closest} to $a$, in the sense that
if $a \apart b$ then $a \out l$. This can be stated in a strong or a weak form.
It can also be stated for planes instead of lines.

\defn

\f
The \i{linear form of the weak closest-point hypothesis (lwCPH)} is

$\forall l\ \forall a\ (\forall b\from l\ a \apart b \imp a \out l)$.

\smallskip\f
The \i{linear form of the strong closest-point hypothesis (lsCPH)} is

$\forall l\ \forall a\ \exists b\from l\ (a \apart b \imp a \out l)$.

\smallskip\f
The \i{planar form of the weak closest-point hypothesis (pwCPH)} is

$\forall P\ \forall a\ (\forall b\from P\ a \apart b \imp a \out P)$.

\smallskip\f
The \i{planar form of the strong closest-point hypothesis (psCPH)} is

$\forall P\ \forall a\ \exists b\from P\ (a \apart b \imp a \out P)$.

\medskip\f
Note that some authors would define $a \out l$ as $\forall b\from l\ a \apart
b$ and $a \out P$ as $\forall b\from P\ a \apart b$, in which case lwCPH and
pwCPH would automatically be true, but I do not do so, because I regard
$\out$, not $\in$, as the primitive incidence relation.

\theorem 1.21.

\item{(i)} lsCPH implies lwCPH

\item{(ii)} psCPH implies pwCPH

\item{(iii)} lwCPH implies pwCPH

\item{(iv)} lsCPH implies psCPH

\indentedlayout{

\proof

(i,ii) are immediate.

\smallbreak

(iii)

Assume the linear weak closest-point hypothesis.

\ind Consider any plane $P$ and any point $a$ such that $\forall b\from P\ a
\apart b$.

\iind By theorem~1.4(iv) choose a point $c \out P$.

\iind Then $c \apart a \OR a \out P$.

\iind Suppose $c \apart a$.

\iiind By theorem~1.4(ii) choose a point $d \in P$ such that $d \out ac$.

\iiind Choose the plane $Q \equiv acd$.

\iiind Since $c \out P$ and $c \in Q$ we have $P \apart Q$,

\iiind and since $d \in P,Q$ this gives $P \meets Q$,

\iiind so choose the line $l$ such that $P \meets_l Q$.

\iiind Since $l \liesin P$ we have $\forall b\from l\ a \apart b$,

\iiind so by the lwCPH $a \out l$,

\iiind so since $a \in Q$ this gives $a \out P$.

\iind This shows that $c \apart a \imp a \out P$.

\iind So in either case $a \out P$.

\ind This shows that $\forall P\ \forall a\ (\forall b\from P\ a \apart b \imp
a \out P)$.

This shows that lwCPH implies pwCPH.

\medbreak

(iv)

Assume the linear strong closest-point hypothesis.

\ind Consider any plane $P$ and any point $a$.

\iind By theorem~1.4(iv) choose a point $c \out P$.

\iind Then $c \apart a \OR a \out P$.

\iind Suppose $c \apart a$.

\iiind By theorem~1.4(ii) choose a point $d \in P$ such that $d \out ac$.

\iiind Choose the plane $Q \equiv acd$.

\iiind Since $c \out P$ and $c \in Q$ we have $P \apart Q$,

\iiind and since $d \in P,Q$ this gives $P \meets Q$,

\iiind so choose the line $l$ such that $P \meets_l Q$.

\iiind By the lsCPH choose a point $b\from l$ such that $a \apart b \imp
a \out l$.

\iiind Then $b \in l \liesin P$,

\iiind and since $a \in Q$ we have $a \apart b \imp a \out l \imp a \out P$.

\iiind Thus $\exists b\from P\ (a \apart b \imp a \out P)$.

\iind This shows that $c \apart a \imp \exists b\from P\ (a \apart b \imp a
\out P)$.

\iind If $a \out P$ then, choosing any $b\from P$, we have $\exists b\from P\
(a \apart b \imp a \out P)$.

\iind So in either case $\exists b\from P\ (a \apart b \imp a \out P)$.

\ind This shows that $\forall P\ \forall a\ \exists b\from P\ (a \apart b \imp a
\out P)$.

This shows that lsCPH implies psCPH. \qed }

\medbreak\f
As things stand, the closest-point hypotheses are supplementary hypotheses of
incidence geometry that do not follow from the incidence axioms. Therefore I
shall indicate explicitly when I use them. They are however theorems of
incidence-order-geometry; see theorem~4.1 below. (They are of course
classically valid as a matter of pure logic.)

\subhead{1.8. Triple models}
In this section we consider triple models of incidence geometry, $\IG(\Cal
R)\equiv\igeom{_0}$, as defined in \S0.22, based on any substantial ordered
division algebra $\Cal R$; \ic{point}, \ic{line} and \ic{plane} mean element of
$\P_0$, element of $\L_0$, and element of $\Pl_0$, respectively; we drop the $0$
subscripts on $\out_0, \in_0$. Variables denote points, lines and planes in the
usual way.

\theorem 1.22. For any substantial ordered division algebra $\Cal R$, the
triple model $\IG(\Cal R)$ is an incidence geometry.

\indentedlayout{

\proof We have already shown in theorem~0.56 and theorem~0.57 that $\P_0$,
$\L_0$ and $\Pl_0$ are sharp sets and that $\out$ respects apartness
(axiom~1.1). It remains to check that the axioms 1.2--1.11 hold.

\medbreak
\i{Axiom 1.2.}

Consider any separate points $a,b$.

\ind Choose the line $l \equiv (a,b)$.

\ind Then $a \in l$ since $a-a \propto b-a$,

\ind and $b \in l$ since $b-a \propto b-a$.

\ind Thus $\exists l\ a,b \in l$.

This shows that $\forall^\#a,b\ \exists l\ a,b \in l$.

\medbreak
\i{Axiom 1.3.}

Consider any points $a,b$ such that $a \apart b$, and any lines $l,m$ such that
$l\apart m$ and $a,b \in l$.

\ind We have $l \equiv (c,d)$ and $m \equiv (e,f)$ for some separate points
$c,d$ and separate points $e,f$.

\ind Since $a,b \in l$, this means $a-c \propto d-c$ and $b-c \propto d-c$,

\ind so $b-a \propto d-c$. (1)

\ind Since $l\apart m$, this means $d-c \propapart f-e \OR d-c \propapart e-c$.
(2)

\ind Suppose $d-c \propapart f-e$.

\iind Then, by theorem~0.44(iv) and (1), $b-a \propapart f-e$,

\iind so by theorem~0.45(i,iii) $a-e \propapart f-e \OR b-e \propapart f-e$

\iind so $a \out m \OR b \out m$.

\ind This shows that $d-c \propapart f-e \imp a;b \out m$. (3)

\ind Suppose $d-c \propapart e-c$.

\iind Since $a \in l$, this means $a-c \propto d-c$,

\iind so by theorem~0.45(ii,iii) $a-e \propapart d-c$,

\iind so by theorem~0.44(c$'$), $a-e \propapart f-e \OR f-e \propapart d-c$,

\iind so by (3) $a \out m \OR a;b \out m$,

\iind i.e., $a;b \out m$.

\ind This shows that $d-c \propapart e-c \imp a;b \out m$. (4)

\ind By (2), (3) and (4), $a;b \out m$.

This shows that $\forall^\# a,b\ \forall^\# l,m\ (a,b \in l \imp a;b \out m)$.

\medbreak
\i{Axiom 1.4.}

Consider any line $l$.

\ind Then $l \equiv (a,b)$, for some points $a,b$ such that $a \apart b$.

\ind Now, $a \in l$, since $a-a \propto b-a$,

\ind and $b \in l$, since $b-a \propto b-a$,

\ind thus $\exists^\# a,b\ a,b \in l$.

This shows that $\forall l\ \exists^\# a,b\ a,b \in l$.

\medbreak
\i{Axiom 1.5.}

Consider any points $a,b,c$ such that $\forall l\ a;b;c \out l$.

\ind By theorem~0.58, $a \apart b$,

\ind so choose the line $l \equiv (a,b)$.

\ind Then $a;b;c \out l$,

\ind so in fact $c \out l$,

\ind which means that $c-a \propapart b-a$,

\ind so by theorem~0.60(v) $\exists P\ a,b,c \in P$.

This shows that $\forall a,b,c\ (\forall l\ a;b;c \out l \imp \exists P\ a,b,c
\in P)$.

\medbreak
\i{Axiom 1.6.}

Consider any points $a,b,c$ such that $\forall l\ a;b;c \out l$ and any separate
planes $P,Q$ such that $a,b,c \in P$.

\ind By theorem~0.58, $a \apart b$,

\ind so (taking $l=ab$) $c \out ab$,

\ind i.e., $c-a \propapart b-a$.

\ind Define the triples $p \equiv (P_1,P_2,P_3)$ and $q \equiv (Q_1,Q_2,Q_3)$.

\ind Then $(c-a) \cdot p,\, (b-a) \cdot p = 0$.

\ind By theorem~0.59, $p \propfromapart q \OR a \out P;Q$.

\ind Suppose $p \propfromapart q$.

\iind By theorem~0.53(iv) $(c-a) \cdot q;\, (b-a) \cdot q \apart 0$,

\iind so $a \cdot q \apart c \cdot q \OR a \cdot q \apart b \cdot q$,

\iind so $(a \cdot q \apart Q_4 \OR Q_4 \apart c \cdot q) \OR
(a \cdot q \apart Q_4 \OR Q_4 \apart b \cdot q)$,

\iind so $a;b;c \out Q$.

\ind This shows that $p \propfromapart q \imp a;b;c \out Q$.

\ind We can exclude the case $a \out P$ by hypothesis,

\ind so in all cases $a;b;c \out Q$.

This shows that $\forall a,b,c\ (\forall l\ a;b;c \out l \imp \forall^\# P,Q\
(a,b,c \in P \imp a;b;c \out Q))$.

\medbreak
\i{Axiom 1.7.}

Consider any plane $P$.

\ind Then $P_1 \apart 0 \OR P_2 \apart 0 \OR P_3 \apart 0$.

\ind Suppose $P_1 \apart 0$.

\iind Choose points $a \equiv (P_4P_1\inv,0,0)$ and $b \equiv
(P_4P_1\inv-P_2P_1\inv,1,0)$ and $c \equiv (P_4P_1\inv - P_3P_1\inv,0,1)$.

\iind Then $a_1P_1 + a_2P_2 + a_3P_3 = P_4$ and $b_1P_1 + b_2P_2 + b_3P_3 =
P_4$ and $c_1P_1 + c_2P_2 + c_3P_3 = P_4$,

\iind so $a,b,c \in P$.

\iind Since $(b-a)_2 \apart 0$ and $(c-a)_2 (b-a)_2\inv (b-a)_3 = 0 \apart
(c-a)_3$, we have $b-a \propapart c-a$.

\iind Consider any line $l \equiv (d,e)$.

\iiind By theorem~0.44(c$'$) $b-a \propapart e-d \OR e-d \propapart c-a$,

\iiind so, applying theorem~0.45(i) to both disjuncts, \newline
$(b-d \propapart e-d \OR d-a \propapart e-d) \OR (e-d \propapart c-d \OR e-d
\propapart d-a)$,

\iiind so $b-d \propapart e-d \OR a-d \propapart e-d \OR
c-d \propapart e-d \OR a-d \propapart e-d$,

\iiind so $b \out l \OR a \out l \OR c \out l \OR a \out l$,

\iiind so $a;b;c \out l$.

\iind This shows that $\forall l\ a;b;c \out l$.

\iind Thus $\exists a,b,c\from P\ \forall l\ a;b;c \out l$.

\ind This shows that $P_1 \apart 0 \imp \exists a,b,c\from P\ \forall l\ a;b;c
\out l$.

\ind The same conclusion follows from $P_2 \apart 0$ and $P_3 \apart 0$.

\ind Hence in all three cases $\exists a,b,c\from P\ \forall l\ a;b;c \out l$.

This shows that $\forall P\ \exists a,b,c\from P\ \forall l\ a;b;c \out l$.

\medbreak
\i{Axiom 1.8.}

Consider any separate planes $P,Q$ and any point $a\from P,Q$.

\ind Define triples $p \equiv (P_1,P_2,P_3)$ and $q \equiv (Q_1,Q_2,Q_3)$.

\ind By theorem~0.59 $p \propfromapart q \OR a \out P,Q$,

\ind so in fact $p \propfromapart q$.

\ind By theorem~0.53(i) (reversed) choose a triple $z\apart\0$ such that $z
\cdot p,\, z \cdot q = 0$,

\ind and define a point $b \equiv a+z$.

\ind Then $b \apart a$ and $b \cdot p = a \cdot p = P_4$ and $b \cdot q = a
\cdot q = Q_4$, so $b \in P,Q$.

\ind Thus $\exists b\!\apart\!a\ b \in P,Q$.

This shows that $\forall^\# P,Q\ \forall a\from P,Q\ \exists b\!\apart\!a\ b \in
P,Q$.

\medbreak
\i{Axiom 1.9.}

Consider any plane $P$, any line $l \equiv (d,e)$, any separate points $a,b \in
P,l$, and any point $c\out P$.

\ind Since $a,b \in l$ we have $a-d \propto e-d$ and $b-d \propto e-d$,

\ind so $b-a \propto e-d$,

\ind so $(a,b) = l$.

\ind Define a triple $p \equiv (P_1,P_2,P_3)$.

\ind Since $a,b \in P$ and $c \out P$ we have $a \cdot p = P_4$, $b \cdot p =
P_4$ and $c \cdot p \apart P_4$,

\ind so $(c-a) \cdot p \apart 0$ and $(b-a) \cdot p = 0$,

\ind so by theorem~0.49(v) $c-a \propapart b-a$,

\ind so $c \out (a,b) = l$.

This shows that $\forall P\ \forall l\ \forall^\# a,b \from P,l\ \forall
c\!\out\! P\ c \out l$.

\medbreak
\i{Axiom 1.10.}

Choose an arbitrary plane, say $P \equiv (1,0,0,0)$.

By axiom~1.7 (proved above) choose points $a,b,c \in P$ such that $\forall l\
a;b;c \out l$.

Thus $\exists a,b,c\ \forall l\ a;b;c \out l$.

\medbreak
\i{Axiom 1.11.}

Choose points $a \equiv (0,0,0)$, $b \equiv (1,0,0)$, $c \equiv (0,1,0)$ and $d
\equiv (0,0,1)$.

Consider any plane $P$.

\ind Define the triple $p \equiv (P_1,P_2,P_3)$.

\ind Now $P_1; P_2; P_3 \apart 0$,

\ind so $b \cdot p;\ c \cdot p;\, d \cdot p \apart a \cdot p$,

\ind so $a \cdot p;\ b \cdot p;\ c \cdot p;\, d \cdot p \apart P_4$,

\ind so $a;b;c;d \out P$.

This shows that $\forall P\ a;b;c;d \out P$.

Thus $\exists a,b,c,d\ \forall P\ a;b;c;d \out P$.

\medbreak

This completes the proof that $\IG(\Cal R)$ is an incidence geometry. \qed }

\theorem 1.23. In any triple model $\IG(\Cal R)$,

\item{(i)} $\forall a,b,c\ (a,b,c \cl \iff c-a \propapart b-a)$

\item{(ii)} $\forall a,b,c,d\ (a,b,c,d \cp \iff (d-a,c-a,b-a) \spans)$

\indentedlayout{

\proof

(i) is given by theorem~0.60(ii).

\medbreak

(ii)

Consider any points $a,b,c,d$.

\ind Suppose $a,b,c,d$ are contraplanar.

\iind Thus $a,b,c$ are contralinear and $d \out abc$,

\iind so by part~(i) $c-a \propapart b-a$,

\iind so by theorem~0.60(vi), with $P \equiv abc$, $(d-a,c-a,b-a)$ spans.

\ind This shows that $a,b,c,d \cp \imp (d-a,c-a,b-a) \spans$.

\ind Conversely suppose $(d-a,c-a,b-a)$ spans.

\iind By theorem~0.52(ii) and theorem~0.54(ii) $c-a \propapart b-a$,

\iind so by part~(i) $a,b,c$ are contralinear.

\iind By theorem~0.60(vi), with $P \equiv abc$, $d \out abc$,

\iind so $a,b,c,d$ are contraplanar.

\ind This shows that $(d-a,c-a,b-a) \spans \imp a,b,c,d \cp$.

This shows that $\forall a,b,c,d\ (a,b,c,d \cp \iff (d-a,c-a,b-a) \spans)$. \qed
}

\theorem 1.24. In any triple model $\IG(\Cal R)$,

\item{(i)} $\forall l\equiv(a,b)\ \forall m\equiv(c,d)\ (l \meets m \iff b-a
\propapart d-c \and \exists p\!\apart\!\0\ a\cdot p,\, b\cdot p,\, c\cdot p =
d\cdot p)$

\item{(ii)} $\forall P\ \forall l \equiv (a,b)\ (P \meets l \iff (b-a) \cdot
(P_1,P_2,P_3) \apart 0)$

\item{(iii)} $\forall P,Q\ (P \meets Q \iff (P_1,P_2,P_3) \propfromapart
(Q_1,Q_2,Q_3))$

\indentedlayout{

\proof

(i)

Consider any lines $l \equiv (a,b)$ and $m \equiv (c,d)$.

\ind Suppose $l \meets m$.

\iind Choose the point $e$ such that $l \meets_e m$.

\iind Then $e-a \propto b-a$ and $e-c \propto d-c$.

\iind Also $l \apart m$, so $b-a \propapart d-c \OR b-a \propapart c-a$.

\iind Suppose $b-a \propapart c-a$.

\iiind Since $a \apart b$ we have $a \apart e \OR e \apart b$.

\iiind Suppose $a \apart e$.

\iiiind Then $e-a \apart \0$,

\iiiind so since $e-a \propto b-a \propapart c-a$ theorem~0.44(iv) gives $e-a
\propapart c-a$,

\iiiind so since $e-a \propto e-a$ theorem~0.45(v) gives $e-a \propapart e-c$,

\iiiind so since $b-a,d-c \apart \0$ and $b-a \propto e-a \propapart e-c
\propto d-c$ theorem~0.44(iv,v) give $b-a \propapart d-c$.

\iiind This shows that $a \apart e \imp b-a \propapart d-c$.

\iiind Similarly $e \apart b \imp b-a \propapart d-c$.

\iiind Thus in both cases $b-a \propapart d-c$.

\iind This shows that $b-a \propapart c-a \imp b-a \propapart d-c$.

\iind Thus in both cases $b-a \propapart d-c$.

\iind By theorem~0.53(i) choose a triple $p \apart \0$ such that $(b-a)\cdot
p,\ (d-c)\cdot p = 0$.

\iind Then by theorem~0.49(vi) $(e-a)\cdot p,\, (e-c) \cdot p = 0$,

\iind so $b \cdot p = a \cdot p = e \cdot p = c \cdot p = d \cdot p$.

\iind Thus $\exists p\!\apart\!\0\ a\cdot p,\, b\cdot p,\, c\cdot p =
d\cdot p$.

\ind This shows that $l \apart m \imp b-a \propapart d-c \and
\exists p\!\apart\!0\ a\cdot p,\, b\cdot p,\, c\cdot p =
d\cdot p$.

\ind Conversely suppose $b-a \propapart d-c$ and $\exists p\!\apart\!\0\ a\cdot
p,\, b\cdot p,\, c\cdot p = d\cdot p$.

\iind Choose such a triple $p$.

\iind Then $(b-a) \cdot p,\ (d-c) \cdot p,\, (c-a) \cdot p = 0$,

\iind so by theorem~0.53(iii) choose $x,y:\R$ such that $c-a = x(b-a) +
y(d-c)$.

\iind Choose a point $e \equiv a+x(b-a) = c-y(d-c)$.

\iind Then $e-a = x(b-a) \propto b-a$, so $e \in l$,

\iind and $e-c = -y(d-c) \propto d-c$, so $e \in m$.

\iind From $b-a \propapart d-c$ we have $l \apart m$.

\iind so $l \meets m$.

\ind This shows that $b-a \propapart d-c \and \exists p\!\apart\!\0\ a\cdot
p,\, b\cdot p,\, c\cdot p = d\cdot p \imp l \meets m$.

This shows that $\forall l\equiv(a,b)\ \forall m\equiv(c,d)\ (l \meets m \iff
b-a \propapart d-c \and \exists p\!\apart\!\0\ a\cdot p,\, b\cdot p,\, c\cdot p
= d\cdot p)$.

\medbreak

(ii)

Consider any plane $P$ and any line $l \equiv (a,b)$.

\ind Define the triple $p \equiv (P_1,P_2,P_3)$.

\ind Suppose $P \meets l$.

\iind Choose the point $c$ such that $P \meets_c l$,

\iind and, since $l \liesout P$, choose a point $d \from l$ such that $d \out
P$.

\iind Then $c \cdot p = P_4$ and $d \cdot p \apart P_4$,

\iind so $(d-c) \cdot p \apart 0$.

\iind Since $c,d \in l$ we have $c-a \propto b-a$ and $d-a \propto b-a$,

\iind so $d-c \propto b-a$,

\iind so, since $a \apart b$, theorem~0.49(iv) gives $(b-a) \cdot p \apart 0$.

\ind This shows that $P \meets l \imp (b-a) \cdot p \apart 0$.

\ind Conversely suppose $(b-a) \cdot p \apart 0$.

\iind Choose the point $c \equiv (b \cdot p - P_4)((b-a) \cdot p)\inv a + (P_4
- a \cdot p)((b-a) \cdot p)\inv b$.

\iind Then, using theorem~0.23(xxv),
$$\eqalign{
c \cdot p
&= (b \cdot p - P_4)((b-a) \cdot p)\inv (a \cdot p)+ (P_4
- a \cdot p)((b-a) \cdot p)\inv (b \cdot p) \cr
&= - P_4((b-a) \cdot p)\inv (a \cdot p)+ P_4 ((b-a) \cdot p)\inv (b \cdot p) \cr
&= P_4((b-a) \cdot p)\inv (b \cdot p - a \cdot p) \cr
&= P_4,
}$$

\iind so $c \in P$,

\iind and $c - a = (P_4 - a \cdot p)((b-a) \cdot p)\inv (b-a) \propto b-a$, so
$c \in l$.

\iind Since $a \cdot p \apart b \cdot p$ we have
$a \cdot p \apart P_4 \OR P_4 \apart b \cdot p$,

\iind so $a;b \out P$,

\iind so $l \liesout P$.

\iind This establishes that $P \meets_c l$, so $P \meets l$.

\ind This shows that $p \cdot (b-a) \apart 0 \imp P \meets l$.

This shows that $\forall P\ \forall l \equiv (a,b)\ (P \meets l \iff (b-a) \cdot
(P_1,P_2,P_3) \apart 0)$.

\medbreak

(iii)

Consider any planes $P,Q$.

\ind Define the triples $p \equiv (P_1,P_2,P_3)$ and $q \equiv (Q_1,Q_2,Q_3)$.

\ind Suppose $P \meets Q$.

\iind Choose a point $a \in P,Q$.

\iind Now $P \apart Q$ as planes,

\iind so by theorem~0.59 $p \propfromapart q \OR a \out P;Q$,

\iind so in fact $p \propfromapart q$.

\ind This shows that $P \meets Q \imp p \propfromapart q$.

\ind Conversely suppose $p \propfromapart q$.

\iind Choose $i,j:\set{1,2,3}$ such that $P_i,Q_j \apart 0$ and $Q_iQ_j\inv
P_j P_i\inv \apart 1$.

\iind Then $P \propapart Q$, i.e., $P \apart Q$ as planes.

\iind Choose a triple $a$ as follows.

\iind We have $i \ne j$ and $P_j P_i\inv Q_i Q_j\inv \apart 1$,

\iind so by theorem~0.24 choose $a_i,a_j\from\R$ such that $a_iP_i +
a_jP_j = P_4$ and $a_iQ_i + a_jQ_j = Q_4$,

\iind and choose the other component of $a$ as $0$.

\iind Then $a \cdot p = a_iP_i + a_jP_j = P_4$ and $a \cdot q = a_iQ_i + a_jQ_j
= Q_4$,

\iind so $a \in P,Q$,

\iind so $\exists a\ a \in P,Q$.

\iind Thus $P \meets Q$.

\ind This shows that $p \propfromapart q \imp P \meets Q$.

This shows that $\forall P,Q\ (P \meets Q \iff (P_1,P_2,P_3) \propfromapart
(Q_1,Q_2,Q_3))$. \qed }

\theorem 1.25. Any triple model $\IG(\Cal R)$ satisfies the lsCPH (and
hence all the other versions of CPH).

\indentedlayout{

\proof

Consider any line $l \equiv (c,d)$ and any point $a$.

\ind Choose a triple $p \equiv d-c \apart \0$,

\ind and a plane $P \equiv (p_1,p_2,p_3,\, a \cdot p)$.

\ind Then $(d-c) \cdot p > 0$,

\ind so by theorem~1.24(ii) $P \meets l$,

\ind so choose the point $b$ such that $P \meets_b l$.

\ind Then $a \apart b \iff a \out P;l$,

\ind but $a \cdot p = P_4$, so $a \in P$,

\ind so in fact $a \apart b \imp a \out l$.

\ind Thus $\exists b\from l\ (a \apart b \imp a \out l)$.

This shows that $\forall l\ \forall a\ \exists b\from l\ (a \apart b \imp a \out
l)$, i.e., lsCPH. \qed }

\medbreak\f
The next theorem is the key to all the things that are \i{not} provable in
constructive incidence geometry.

\theorem 1.26. Weak counterexample to $\forall a,b\ \exists l\ a,b \in l$.

\indentedlayout{

\proof

Choose the standard triple model $\IG(\Cal R)$, based on the ordered field of
real numbers $\Cal R\equiv\orf{}$.

Suppose that $\forall a,b\ \exists l\ a,b \in l$.

\ind Choose the point $a \equiv (0,0,0)$.

\ind Consider any triple $b:\R^3$.

\iind By hypothesis choose a line $l \equiv (c,d)$ such that $a,b \in l$.

\iind Then $a-c \propto d-c$ and $b-c \propto d-c$.

\iind Choose a triple $y \equiv (d-c)/\norm{d-c}$ (since $\Cal R$ is
Pythagorean).

\iind Then $\norm y^2 = 1$ and $b = b-a \propto d-c \propto y$.

\iind Thus $\exists y:\R^3\ (\norm y^2 = 1 \and b \propto y)$.

\ind This shows that $\forall b:\R^3\ \exists y:\R^3\ (\norm y^2 = 1 \and b
\propto y)$,

\ind so by theorem~0.64(ii) $\forall t:\R\ (t \le 0 \OR t \ge 0)$.

This shows that $\forall a,b\ \exists l\ a,b \in l \imp \forall t:\R\ (t \le 0
\OR t \ge 0)$ in $\IG(\Cal R)$.

This is a weak counterexample to $\forall a,b\ \exists l\ a,b \in l$. \qed }

\subhead{1.9. The independence of the incidence axioms}
In order to show that the incidence axioms are mutually independent we must
find, for each axiom, a model in which the axiom is false but all the other
axioms hold. This can be done for some of them as follows.

\blob Denying axiom~1.3. Take any triple model $\IG(\Cal R)$, but with all
lines duplicated, i.e., every two separate points $a,b$ lie on two separate
lines.

\blob Denying axiom~1.4. Take any triple model $\IG(\Cal R)$, plus an
additional line with no incident points (all points lie out of it).

\blob Denying axiom~1.5. Take any triple model $\IG(\Cal R)$, but with all
planes removed.

\blob Denying axiom~1.6. Take any triple model $\IG(\Cal R)$, but with all
planes duplicated, i.e., every contralinear points $a,b,c$ lie on two separate
planes.

\blob Denying axiom~1.7. Take any triple model $\IG(\Cal R)$, plus an
additional plane with no incident points (all points lie out of it).

\blob Denying axiom~1.10. Take a one-dimensional model $\igeom{}$, with $\P =
\set{a,b,c,d}$, $\L = \set l$ and $\Pl = \emptyset$, with $a,b,c,d$ separate
and $a,b,c,d \in l$.

\blob Denying axiom~1.11. Take any triple model $\IG(\Cal R)$, but restricted to
a plane, i.e., two-dimensional geometry, consisting of one plane and the points
and lines in that plane.

\medskip\f
Finding a model that denies axiom~1.2 is not so easy, for it is almost a
consequence of the other axioms.

\theorem 1.27. Axioms~1.1, 1.5, 1.6 and 1.11 imply $\forall a,b\ \NOT \forall l\
a;b \out l$.

\indentedlayout{

\proof

Assume axioms~1.1, 1.5, 1.6 and 1.11.

\ind Consider any points $a,b$ such that $\forall l\ a;b \out l$.

\iind This means that $a,a,b$ are contralinear (i.e., $\forall l\ a;a;b \out
l$),

\iind so by axiom~1.5 choose a plane $P$ such that $a,a,b \in P$.

\iind By axiom~1.11 choose points $c,d,e,f$ such that $\forall P\ c;d;e;f \out
P$.

\iind Then $c;d;e;f \out P$.

\iind Suppose $c \out P$.

\iiind Note that $\forall l\ a;b;c \out l$,

\iiind so by axiom~1.5 choose a plane $Q$ such that $a,b,c \in Q$.

\iiind Since $c \out P$ axiom~1.1 gives $c \out Q \OR Q \apart P$,

\iiind but $c \in Q$ so in fact $Q \apart P$,

\iiind so by axiom~1.6 $a;a;b \out P$,

\iiind which is false.

\iind This rules out $c \out P$.

\iind Similarly we rule out $d \out P$, $e \out P$ and $f \out P$.

\iind This gives a contradiction.

\ind This shows that $\forall a,b\ \NOT\forall l\ a;b \out l$.

This shows that axioms~1.1, 1.5, 1.6 and 1.11 imply $\forall a,b\ \NOT \forall
l\ a;b \out l$. \qed }

\medskip\f
With classical logic $\forall a,b\ \NOT\forall l\ a;b \out l$ would imply
$\forall a,b\ \exists l\ a,b \in l$, which is stronger than axiom~1.2. Thus
axiom~1.2 is classically redundant. (Did Hilbert overlook this? Probably not. I 
presume that when he spoke of
\ic{Three points $A$, $B$ and $C$ not situated in the same straight line} he
meant three \i{distinct} points, so he did not mean to allow the $a,a,b$ trick that I
have used in the above proof.)

Axioms~1.1, 1.8 and 1.9 are left as an exercise for the reader.

\newpage

\ifx\globalsisloaded\relax\else
\let\globalsisloaded=\relax\fi

\def\runninghead{\S2: Incidence-order geometries}

\head{Chapter 2: Incidence-Order Geometries}

\bigbreak\f
\S2.1. Incidence-order geometries

\f
\S2.2. Ordered tuples of points

\f
\S2.3. Two-dimensional forms of Pasch's axiom

\f
\S2.4. Dividing a line, plane or space into two \ic{sides}

\f
\S2.5. Parallel and meeting planes and lines

\f
\S2.6. Line segments

\f
\S2.7. Polylines

\f
\S2.8. Halflines

\f
\S2.9. Angles

\f
\S2.10. Halfplanes, cells and polygons

\f
\S2.11. The order topology

\f
\S2.12. Triple models

\subhead{2.1. Incidence-order geometries}
Incidence-order geometry is based on the incidence relations $\out$ and $\in$,
and a \ic{betweenness} or \ic{order} relation, $\B(a,b,c)$, which holds when
$a,b,c$ lie on a line with $b$ between $a$ and $c$. This is affine geometry, but
for the full strength of affine geometry we must await the Euclidean axioms, in
the next chapter.

There is a serious limitation in this way of axiomatising the concept of order
of points on a line: it rules out spherical geometry, permitting only Euclidean
and hyperbolic geometry. To include spherical geometry we would need to replace
$\B$ by a quaternary relation on points on a line. I leave this as an exercise
for the reader.

\defn An \i{incidence-order geometry} is a quintuple $\iogeom{}$,
where $\igeom{}$ is an incidence geometry and $\B$ is a ternary relation on
$\Pl$, satisfying the following axioms.

\item{2.1} $\forall a,b,c\ (\B(a,b,c) \imp \,\apart\!(a,b,c))$

\item{2.2} $\forall a,b,c\ (\B(a,b,c) \imp \exists l\ a,b,c\in l)$

\item{2.3} $\forall a,b,c\ (\B(a,b,c) \imp \B(c,b,a))$

\item{2.4} $\forall^\# a,c\ \exists b\ \B(a,b,c)$

\item{2.5} $\forall^\# a,b\ \exists c\ \B(a,b,c)$

\item{2.6} $\forall l\ \forall^\# a,b,c\from l\ (\B(a,b,c) \OR \B(b,c,a) \OR
\B(c,a,b))$

\item{2.7} $\forall a,b,c,d\ (\B(a,b,c) \and \B(b,c,d) \imp \B(a,b,d))$

\item{2.8} (Pasch's axiom) $\forall P\ \forall a,b,c\out P\ (\exists d\from P\
\B(a,d,b) \imp \exists e\from P\ \B(a,e,c) \OR \newline
{\exists f\from P\ \B(c,f,b)})$

\item{2.9} $\forall P\ \forall a,b,c,d,e,f\ (\B(a,d,b) \and \B(a,e,c) \and
\B(c,f,b) \and a,b,c \out P \imp d;e;f \out P)$

\medbreak\f
These axioms are constructive versions of Hilbert's axioms of order. Axioms~2.1
and 2.2 are implicit in Hilbert's description. Axiom~2.3 is Hilbert's
axiom~II,I. Axioms~2.4 and 2.5 are Hilbert's axiom~II,2. Axiom~2.6 is Hilbert's
axiom~II,3, except that Hilbert's axiom stipulates that only one of the three
disjuncts holds; I derive this from the other axioms. Axiom~2.7 is a drastically
simplified version of Hilbert's axiom~II,4: \ic{Any four points $A,B,C,D$ of a
straight line can always be so arranged that $B$ shall lie between $A$ and $C$
and also between $A$ and $D$, and, furthermore, that $C$ shall lie between $A$
and $D$ and also between $B$ and $D$.}

Axiom~2.8 is Hilbert's axiom~II,5, except that Hilbert states a two-dimensional
form of it (as in theorem~2.12 below), but I prefer a three-dimensional form.
Also, Hilbert says \ic{either \dots or}, implying that the two disjuncts
$\exists e\from P\ \B(a,e,c)$ and $\exists f\from P\ \B(c,f,b)$ are mutually
exclusive. I enforce this mutual exclusivity by an additional axiom, 2.9. Note
that axiom~2.9 is \i{almost} redundant: see theorem~2.2 below.

\medbreak\f
In this chapter (until we consider triple models in \S2.12), consider an
arbitrary incidence-order geometry $\iogeom{}$. All the theorems of chapter 1
still apply.

\theorem 2.1.

\item{(i)} $\forall a,b,c,d\ (\B(a,b,c) \and \B(b,c,d) \imp \B(a,c,d))$

\item{(ii)} $\forall l\ \forall a,b,c,a'\from l\ (\B(a,b,c) \imp a \apart a' \OR
\B(a',b,c))$

\item{(iii)} $\forall l\ \forall a,b,c,b'\from l\ (\B(a,b,c) \imp b \apart b'
\OR \B(a,b',c))$

\item{(iv)} $\B$ respects equality

\item{(v)} $\forall l\ \forall a,b,c,d\from l\ (a \apart d \and \B(b,a,c) \imp
\B(b,a,d) \OR \B(d,a,c))$

\item{(vi)} $\forall l\ \forall a,b,c,d,e\from l\ (\B(a,b,c) \and \B(b,c,d) \imp
\B(a,b,e) \OR \B(e,c,d))$

\item{(vii)} $\forall a,b,c\ \NOT(\B(a,b,c) \and \B(c,a,b))$

\item{(viii)} $\forall a,b,c,d\ (\B(a,b,c) \and \B(b,c,d) \iff
\B(a,b,c) \and \B(a,c,d) \iff \newline
\B(a,b,d) \and \B(b,c,d))$

\item{(ix)} $\forall a,b,c,d\ \NOT(\B(b,a,c) \and \B(b,a,d) \and \B(d,a,c))$

\item{(x)} $\forall l\ \forall a,b,c\from l\ (a,c \apart b \imp \B(a,b,c)
\OR \NOT\B(a,b,c))$

\item{(xi)} $\forall l\ \forall a,b,c,d\from l\ (a \apart c \and \B(a,b,d) \and
\B(c,b,d) \imp \B(c,a,b) \OR \B(a,c,b))$

\indentedlayout{

\proof

(i)

Consider any points $a,b,c,d$ such that $\B(a,b,c)$ and $\B(b,c,d)$.

\ind By axiom~2.3 $\B(c,b,a)$ and $\B(d,c,b)$,

\ind and hence by axiom~2.7 $\B(d,c,a)$,

\ind and hence by axiom~2.3 $\B(a,c,d)$.

This shows that $\forall a,b,c,d\ (\B(a,b,c) \and \B(b,c,d) \imp \B(a,c,d))$.

\medbreak

(ii)

Consider any line $l$ and any points $a,b,c,a'\from l$ such that $\B(a,b,c)$.

\ind Then $\apart\!(a,b,c)$.

\ind By theorem~1.19(i) choose a plane $P$ such that $P \meets_a l$.

\ind Then $a \in P$ and $b,c \out P$.

\ind Since $a \apart b,c$ we have $a \apart a' \OR a' \apart b$ and $a \apart
a' \OR a' \apart c$. (1)

\ind Suppose $a' \apart b,c$.

\iind Then $\apart\!(a',b,c)$,

\iind so by axiom~2.6 $\B(a',b,c) \OR \B(b,a',c) \OR \B(b,c,a')$. (2)

\iind Suppose $\B(b,a',c)$.

\iiind By axiom~2.5 choose a point $d$ such that $\B(d,a,b)$.

\iiind Then $d \in l$ and $d \apart a$, so $d \out P$,

\iiind and by axiom~2.7 $\B(d,a,c)$.

\iiind Axiom~2.9 says $\B(b,a',c) \and \B(d,a,b) \and \B(d,a,c)
\and b,c,d \out P \imp a';a;a \out P$,

\iiind so $a' \out P$,

\iiind so $a \apart a'$.

\iind This shows that $\B(b,a',c) \imp a \apart a'$. (3)

\iind Suppose $\B(b,c,a')$.

\iiind By $\B(a,b,c)$ and axiom~2.7, $\B(a,b,a')$,

\iiind so $a \apart a'$.

\iind This shows that $\B(b,c,a') \imp a \apart a'$. (4)

\iind By (2), (3) and (4), $a \apart a' \OR \B(a',b,c)$.

\ind This shows that $a' \apart b,c \imp a \apart a' \OR \B(a',b,c)$. (5)

\ind By (1) and (5), $a \apart a' \OR \B(a',b,c)$.

This shows that $\forall l\ \forall a,b,c,a'\from l\ (\B(a,b,c) \imp a \apart a'
\OR \B(a',b,c))$.

\medbreak

(iii)

Consider any line $l$ and any points $a,b,c,b'\from l$ such that $\B(a,b,c)$.

\ind Then $\apart\!(a,b,c)$.

\ind By theorem~1.19(i) choose a plane $P$ such that $l \meets_b P$.

\ind Then $b \in P$ and $a,c \out P$

\ind Since $b \apart a,c$, we have $b \apart b' \OR b' \apart a$ and $b \apart
b' \OR b' \apart c$. (1)

\ind Suppose $b' \apart a,c$.

\iind Then $\apart\!(a,b',c)$,

\iind so by axiom~2.6 $\B(a,b',c) \OR \B(b',a,c) \OR \B(a,c,b')$. (2)

\iind Suppose $\B(b',a,c)$.

\iiind By axiom~2.5 choose a point $d$ such that $\B(d,b',a)$.

\iiind Then $d \in l$,

\iiind and by axiom~2.7 $\B(d,b',c)$.

\iiind Since $d \apart b'$ we have $d \apart b \OR b \apart b'$. (3)

\iiind Suppose $d \apart b$.

\iiiind Then $d \out P$.

\iiiind Axiom~2.9 says $\B(a,b,c) \and \B(d,b',a) \and \B(d,b',c) \and a,c,d
\out P \imp b;b';b' \out P$,

\iiiind so $b' \out P$,

\iiiind so $b \apart b'$.

\iiind This shows that $d \apart b \imp b \apart b'$. (4)

\iiind By (3) and (4), $b \apart b'$.

\iind This shows that $\B(b',a,c) \imp b \apart b'$. (5)

\iind Suppose $\B(a,c,b')$.

\iiind By axiom~2.5 choose a point $e$ such that $\B(c,b',e)$.

\iiind Then $e \in l$,

\iiind and by part~(i) $\B(a,b',e)$.

\iiind Since $e \apart b'$, we have $e \apart b \OR b \apart b'$. (6)

\iiind Suppose $e \apart b$.

\iiiind Then $e \out P$.

\iiiind Axiom~2.9 says $\B(a,b,c) \and \B(c,b',e) \and \B(a,b',e) \and a,c,e
\out P \imp b;b';b' \out P$,

\iiiind so $b' \out P$,

\iiiind so $b \apart b'$.

\iiind This shows that $e \apart b \imp b \apart b'$. (7)

\iiind By (6) and (7), $b \apart b'$.

\iind This shows that $\B(a,c,b') \imp b \apart b'$. (8)

\iind By (2), (5) and (8), $b \apart b' \OR \B(a,b',c)$.

\ind This shows that $b' \apart a,c \imp b \apart b' \OR \B(a,b',c)$. (9)

\ind By (1) and (9), $b \apart b' \OR \B(a,b',c)$.

This shows that $\forall l\ \forall a,b,c,b'\from l\ (\B(a,b,c) \imp b \apart b'
\OR \B(a,b',c))$.

\medbreak

(iv)

Consider any points $a,b,c,a'$ such that $\B(a,b,c)$ and $a=a'$.

\ind By axiom~2.2 choose a line $l$ such that $a,b,c \in l$.

\ind Since $\in,\out$ is a conjugate pair of relations, $a' \in l$ also.

\ind By the contrapositive of part~(ii), $\B(a',b,c)$.

This shows that $\forall a,b,c,a'\ (\B(a,b,c) \and a=a' \imp \B(a',b,c))$.

By swapping variables, using axiom~2.3, $\forall a,b,c,c'\ (\B(a,b,c) \and c=c'
\imp \B(a,b,c'))$.

Consider any points $a,b,c,b'$ such that $\B(a,b,c)$ and $b=b'$.

\ind By axiom~2.2 choose a line $l$ such that $a,b,c \in l$.

\ind Since $\in,\out$ is a conjugate pair of relations, $b' \in l$ also.

\ind By the contrapositive of part~(iii), $\B(a,b',c)$.

This shows that $\forall a,b,c,b'\ (\B(a,b,c) \and b=b' \imp \B(a,b',c))$.

Thus $\B$ respects equality.

\medbreak

(v)

Consider any line $l$ and any points $a,b,c,d \from l$ such that $a \apart d$
and $\B(b,a,c)$.

\ind By theorem~1.19(i) choose a plane $P$ such that $P \meets_a l$.

\ind Since $b,c,d \apart a$ and $b,c,d \in l$ this implies $b,c,d \out P$;

\ind it also implies $a \in P$;

\ind so by axiom~2.8 $\exists f\from P\ \B(b,f,d) \OR \exists g\from P\
\B(d,g,c)$.

\ind Suppose $\exists f\from P\ \B(b,f,d)$.

\iind Since $b,d \in l$, $f \in l$,

\iind so since $P \meets_a l$ this gives $f = a$,

\iind so by part~(iv) $\B(b,a,d)$.

\ind This shows that $\exists f\from P\ \B(b,f,d) \imp \B(b,a,d)$.

\ind Suppose $\exists g\from P\ \B(d,g,c)$.

\iind Since $d,c \in l$, $g \in l$,

\iind so since $P \meets_a l$ this gives $g=a$,

\iind so by part~(iv) $\B(d,a,c)$.

\ind This shows that $\exists g\from P\ \B(d,g,c) \imp \B(d,a,c)$.

\ind Combining the two cases, $\B(b,a,d) \OR \B(d,a,c)$.

This shows that $\forall l\ \forall a,b,c,d \from l\ (a \apart d \and \B(b,a,c)
\imp \B(b,a,d) \OR \B(d,a,c)$).

\medbreak

(vi)

Consider any line $l$ and any points $a,b,c,d,e\from l$ such that $\B(a,b,c)$
and $\B(b,c,d)$.

\ind Now, $b \apart c$,

\ind so $b \apart e \OR e \apart c$.

\ind Suppose $b \apart e$.

\iind Since $\B(a,b,c)$, part~(v) gives $\B(a,b,e) \OR \B(e,b,c)$.

\iind Suppose $\B(e,b,c)$.

\iiind Applying part~(i) to $\B(e,b,c)$ and $\B(b,c,d)$ gives $\B(e,c,d)$.

\iind This shows that $\B(e,b,c) \imp \B(e,c,d)$,

\iind and hence $\B(a,b,e) \OR \B(e,c,d)$.

\ind This shows that $b \apart e \imp \B(a,b,e) \OR \B(e,c,d)$.

\ind Suppose $e \apart c$.

\iind Since $\B(b,c,d)$, part~(v) gives $\B(b,c,e) \OR \B(e,c,d)$.

\iind Suppose $\B(b,c,e)$.

\iiind Applying axiom~2.7 to $\B(a,b,c)$ and $\B(b,c,e)$ gives $\B(a,b,e)$.

\iind This shows that $\B(b,c,e) \imp \B(a,b,e)$,

\iind and hence $\B(a,b,e) \OR \B(e,c,d)$.

\ind This shows that $e \apart c \imp \B(a,b,e) \OR \B(e,c,d)$.

\ind Thus in both cases $\B(a,b,e) \OR \B(e,c,d)$.

This shows that $\forall l\ \forall a,b,c,d,e\from l\ (\B(a,b,c) \and \B(b,c,d)
\imp \B(a,b,e) \OR \B(e,c,d))$.

\medbreak

(vii)

Consider any points $a,b,c$ such that $\B(a,b,c)$ and $\B(c,a,b)$.

\ind By axiom~2.7 $\B(c,a,c)$,

\ind so by axiom~2.1 $c \apart c$,

\ind which is false.

This shows that $\forall a,b,c\ \NOT(\B(a,b,c) \and \B(c,a,b))$.

\medbreak

(viii)

Axiom~2.7 gives $\forall a,b,c,d\ (\B(a,b,c) \and \B(b,c,d) \imp \B(a,b,d) \and
\B(b,c,d))$.

Conversely consider any points $a,b,c,d$ such that $\B(a,b,d)$ and $\B(b,c,d)$.

\ind Then $c \apart b$,

\ind and $a,b,c,d \in bd$,

\ind so by part~(v) $\B(a,b,c) \OR \B(c,b,d)$,

\ind but $\B(c,b,d)$ is excluded by $\B(b,c,d)$ and part~(vii) and axiom~2.3,

\ind so $\B(a,b,c)$.

This shows that $\forall a,b,c,d\ (\B(a,b,d) \and \B(b,c,d) \imp \B(a,b,c) \and
\B(b,c,d))$.

Thus $\forall a,b,c,d\ (\B(a,b,c) \and \B(b,c,d) \iff \B(a,b,d) \and
\B(b,c,d))$.

Swapping $a \leftrightarrow d$ and $b \leftrightarrow c$ gives $\forall a,b,c,d\
(\B(d,c,b) \and \B(c,b,a) \iff \B(d,c,a) \and \B(c,b,a))$,

and using axiom~2.3 this gives $\forall a,b,c,d\ (\B(b,c,d) \and \B(a,b,c) \iff
\B(a,c,d) \and \B(a,b,c))$.

This shows that $\forall a,b,c,d\ (\B(a,b,c) \and \B(b,c,d) \iff \B(a,b,c) \and
\B(a,c,d) \iff \B(a,b,d) \and \B(b,c,d))$.

\medbreak

(ix)

Consider any points $a,b,c,d$ such that $\B(b,a,c)$ and $\B(b,a,d)$ and
$\B(d,a,c)$.

\ind Then $\apart\!(b,c,d)$,

\ind and, choosing the line $l \equiv bc$, we have $a,b,c,d \in l$,

\ind so by axiom~2.6 $\B(b,c,d) \OR \B(c,d,b) \OR \B(d,b,c)$.

\ind Suppose $\B(b,c,d)$.

\iind Applying part~(viii) to $\B(b,c,d)$ and $\B(b,a,c)$ gives $\B(a,c,d)$,

\iind which by part~(vii) contradicts $\B(d,a,c)$.

\ind This rules out the case $\B(b,c,d)$.

\ind Similarly (cyclically permuting $b,c,d$) we rule out the cases $\B(c,d,b)$
and $\B(d,b,c)$.

\ind This gives a contradiction.

This shows that $\forall a,b,c,d\ \NOT(\B(b,a,c) \and \B(b,a,d) \and
\B(d,a,c))$.

\medbreak

(x)

Consider any line $l$ and any points $a,b,c \from l$ such that $a,c \apart b$.

\ind By axiom~2.5 choose a point $d$ such that $\B(a,b,d)$.

\ind Then $d \in ab = l$, so by part~(v) $\B(a,b,c) \OR \B(c,b,d)$.

\ind If $\B(c,b,d)$ then by part~(ix) $\NOT\B(a,b,c)$.

\ind Hence $\B(a,b,c) \OR \NOT\B(a,b,c)$.

This shows that $\forall l\ \forall a,b,c\from l\ (a,c \apart b \imp \B(a,b,c)
\OR \NOT\B(a,b,c))$.

\medbreak

(xi)

Consider any line $l$ and any points $a,b,c,d\from l$ such that $a \apart c$,
$\B(a,b,d)$ and $\B(c,b,d)$.

\ind By axiom~2.1 $\apart\!(a,b,c)$,

\ind so by axiom~2.6 $\B(a,b,c) \OR \B(b,c,a) \OR \B(c,a,b)$.

\ind But part~(ix) says that $\NOT(\B(a,b,d) \and \B(a,b,c) \and \B(c,b,d))$,

\ind which simplifies to $\NOT \B(a,b,c)$,

\ind so this leaves two disjuncts, $\B(b,c,a) \OR \B(c,a,b)$,

\ind which can be rearranged using axiom~2.3 to $\B(c,a,b) \OR \B(a,c,b)$.

This shows that $\forall l\ \forall a,b,c,d\from l\ (a \apart c \and \B(a,b,d)
\and \B(c,b,d) \imp \B(c,a,b) \OR \B(a,c,b))$. \qed }

\defn For any points $a,b,c,d$, a relation $\B_4(a,b,c,d)$ is defined by the
following equivalent conditions (see theorem~2.1(viii)).

\item{(a)} $\B(a,b,c) \and \B(b,c,d)$

\item{(b)} $\B(a,b,c) \and \B(a,c,d)$

\item{(c)} $\B(a,b,d) \and \B(b,c,d)$

\theorem 2.2. Assuming only axioms~2.1--8, together with the incidence axioms
and the assumption that $\B$ respects equality,

\item{(i)} this implies a weakened form of axiom~2.9,

\item{} $\forall P\ \forall a,b,c,d,e,f\ (\B(a,d,b) \and \B(a,e,c) \and
\B(c,f,b) \and a,b,c \out P \imp \NOT(d,e,f \in P))$;

\item{(ii)} if in addition we assume the closest-point hypothesis (in the form
lwCPH) then

\item{} $\forall P\ \forall^{\text{cl}} a,b,c\ \forall d,e,f\ (\B(a,d,b)
\and \B(a,e,c) \and \B(c,f,b) \and a,b,c \out P \imp d;e;f \out P)$.

\medskip\f
(Part~(i) shows that, in a system based on classical logic, where it is taken
for granted that every relation respects equality and where $\NOT(d,e,f \in P)$
implies $d;e;f \out P$, axiom~2.9 would follow from the other axioms of
incidence-order geometry. Part~(ii) shows that, even without classical logic, we
can get axiom~2.9 if we assume lwCPH and restrict ourselves to the case where
the points $a,b,c$ are contralinear. Neither (i) nor (ii) however is a
satisfactory substitute for the full axiom.)

\indentedlayout{

\proof

We may use all parts of theorem~2.1 except (ii,iii), since these are the only
parts that use axiom~2.9 (the other parts depend on it only via part~(iv), which
we are assuming anyway).

\smallskip

(i)

Consider any plane $P$ and any points $a,b,c,d,e,f$ such that $\B(a,d,b)$ and
$\B(a,e,c)$ and $\B(c,f,b)$ and $a,b,c \out P$.

\ind Then $\apart\!(a,b,c)$.

\ind Suppose $d,e,f \in P$.

\iind Suppose $a \out bc$.

\iiind Then $ab \meets_a ac$ and $ab \meets_b bc$ and $bc \meets_c ac$,

\iiind so $d \out ac$ and $d \out bc$ and $f \out ac$,

\iiind so $d \apart e$ and $d \apart f$ and $f \apart e$.

\iiind Choose the plane $Q \equiv abc$.

\iiind Then $d,e,f \in Q$ and $P \apart Q$,

\iiind so $P \meets Q$.

\iiind Choose the line $l$ such that $P \meets_l Q$.

\iiind Then $d,e,f \in l$.

\iiind Hence by axiom~2.6 $\B(d,e,f) \OR \B(e,f,d) \OR \B(f,d,e)$.

\iiind Suppose $\B(d,e,f)$.

\iiiind Since $ac \liesin Q$, choose a plane $R$ by theorem~1.19(ii) such
that $Q \meets_{ac} R$.

\iiiind Since $b,d,f \out ac$ and $b,d,f \in Q$ this gives $b,d,f \out R$.

\iiiind Since $e \in ac \liesin R$ and $\B(d,e,f)$, axiom~2.8 gives $\exists
g\from R\ \B(d,g,b) \OR \exists h\from R\ \B(f,h,b)$.

\iiiind Suppose $\exists g\from R\ \B(d,g,b)$.

\iiiiind Choose such a point $g$.

\iiiiind Then $g \in db = ab \liesin Q$ and $g \in R$, so $g \in ac$,

\iiiiind so since $ab \meets_a ac$ this gives $g = a$,

\iiiiind so $\B(d,a,b)$,

\iiiiind which contradicts $\B(a,d,b)$, by theorem~2.1(vii).

\iiiind This rules out the case $\exists g\from R\ \B(d,g,a)$.

\iiiind Suppose $\exists h\from R\ \B(f,h,b)$.

\iiiiind Choose such a point $h$.

\iiiiind Then $h \in fb = bc \liesin Q$ and $h \in R$, so $h \in ac$,

\iiiiind so since $bc \meets_c ac$ this gives $h = c$,

\iiiiind so $\B(f,c,b)$,

\iiiiind which contradicts $\B(b,f,c)$, by theorem~2.1(vii).

\iiiind This rules out the case $\exists h\from R\ \B(f,h,b)$.

\iiiind Thus we have a contradiction.

\iiind This rules out the case $\B(d,e,f)$.

\iiind Similarly we rule out the cases $\B(e,f,d)$ and $\B(f,d,e)$.

\iiind Thus we have a contradiction.

\iind This refutes $a \out bc$, i.e., we have $a \in bc$.

\iind Thus $d,e,f \in bc$.

\iind Since $a,b,c \out P$ we have $bc \not\liesin P$,

\iind so since $d,e,f \in P$ theorem~1.18(ii) gives $d=e=f$,

\iind so $\B(a,d,b)$ and $\B(a,d,c)$ and $\B(c,d,b)$.

\iind From the first and third of these, theorem~2.1(xi) gives $\B(c,a,d) \OR
\B(a,c,d)$,

\iind each of which contradicts $\B(a,d,c)$, by theorem~2.1(vii).

\iind Thus we have a contradiction.

\ind This shows that $\NOT(d,e,f \in P)$.

This shows that $\forall P\ \forall a,b,c,d,e,f\ (\B(a,d,b) \and \B(a,e,c) \and
\B(c,f,b) \and a,b,c \out P \imp \NOT(d,e,f \in P))$.

\medbreak

(ii)

Now assume in addition the linear form of the weak closest-point hypothesis
(lwCPH).

As temporary notation, define, for any plane $P$ and points $a,b$,
$$ a \simapart_P b \iff \exists c\from P\ \B(a,c,b). $$

We begin with a lemma.

Consider any plane $P$, any line $l$, and any points $a,b,c\from l$, such that
$a \out P$ and $c \in P$ and $a \simapart_P b$.

\ind Then $l \liesout P$, so $P \meets_c l$.

\ind Since $a \simapart_P b$, choose a point $c'\from P$ such that
$\B(a,c',b)$.

\ind Then $l = ab$ and $c' \in P,l$, so $c' = c$, so $\B(a,c,b)$.

This shows that $\forall P\ \forall l\ \forall a,b,c\from l\ (a \out P \and c
\in P \and a \simapart_P b \imp \B(a,c,b))$.

Hence by contraposition \newline $\forall P\ \forall l\ \forall a,b,c\from l\ (a
\out P \and c \in P \and \NOT\B(a,c,b) \imp \NOT\, a \simapart_P b)$.~(1)

By theorem~2.1(vii) we obtain a modified form of this, \newline $\forall P\
\forall l\ \forall a,b,c\from l\ (a \out P \and c \in P \and \B(c,a,b) \imp
\NOT\, a \simapart_P b)$.~(2)

Now we come to the main proof.

Consider any plane $P$, any contralinear points $a,b,c$, and any points $d,e,f$,
such that $\B(a,d,b)$ and $\B(a,e,c)$ and $\B(c,f,b)$ and $a,b,c \out P$.

\ind Then $ab \meets_a ac$,

\ind so $d \out ac$ and $e \out ab$,

\ind so $d \apart e$.

\ind Since $b \out ac$ we have $b \apart e$,

\ind and since $c \out ab$ we have $c \apart d$.

\ind Choose the plane $Q \equiv abc$.

\ind Then $d,e,f \in Q$ and $P \apart Q$.

\ind Consider any point $g \in de$.

\iind Then $g \in de \liesin Q$.

\iind Since $d \apart e$ we have $d \apart g \OR g \apart e$.

\iind Suppose $d \apart g$.

\iiind Then by theorem~2.1(x) $\B(e,d,g) \OR \NOT\B(e,d,g)$.

\iiind Suppose $\B(e,d,g)$.

\iiiind By theorem~1.19(ii) choose a plane $R$ such that $Q \meets_{be} R$.

\iiiind Now $b \out ac = ae = ce$, so $a,c \out be$ and $e \out bc =
bf$, so $f \out be$.

\iiiind Also $e \out ab = bd$, so $b \out de = eg$, so $d,g \out be$.

\iiiind Thus $a,c,f,d,g \out R$.

\iiiind Since $e \in R$ and $\B(a,e,c)$ we have $a \simapart_R c$.

\iiiind Since $\B(a,d,b)$, by (2) we get $\NOT\, a \simapart_R d$,

\iiiind so by axiom~2.8 $c \simapart_R d$.

\iiiind Since $\B(e,d,g)$, by (2) we get $\NOT\, d \simapart_R g$,

\iiiind so by axiom~2.8 $c \simapart_R g$.

\iiiind Since $\B(c,f,b)$, by (2) we get $\NOT\, f \simapart_R c$,

\iiiind so by axiom~2.8 $g \simapart_R f$,

\iiiind so $g \apart f$.

\iiind This shows that $\B(e,d,g) \imp g \apart f$.

\iiind Suppose $\NOT\B(e,d,g)$.

\iiiind By theorem~1.19(ii) choose a plane $S$ such that $Q \meets_{cd} S$.

\iiiind Now $c \out ab = ad = bd$, so $a,b \out cd$ and $d \out bc =
cf$, so $f \out cd$.

\iiiind Also $d \out ac = ce$, so $c \out de = dg$, so $e,g \out cd$.

\iiiind Thus $a,b,f,e,g \out S$.

\iiiind Since $d \in S$ and $\B(a,d,b)$ we have $a \simapart_S b$.

\iiiind Since $\B(a,e,c)$, by (2) we get $\NOT\, a \simapart_S e$,

\iiiind so by axiom~2.8 $e \simapart_S b$.

\iiiind Since $\B(c,f,b)$, by (2) we get $\NOT\, f \simapart_S b$,

\iiiind so by axiom~2.8 $e \simapart_S f$.

\iiiind Since $\NOT\B(e,d,g)$, by (1) we get $\NOT\, e \simapart_S g$,

\iiiind so by axiom~2.8 $g \simapart_S f$,

\iiiind so $g \apart f$.

\iiind This shows that $\NOT\B(e,d,g) \imp g \apart f$.

\iiind Thus in both cases $g \apart f$.

\iind This shows that $d \apart g \imp g \apart f$.

\iind Similarly $g \apart e \imp g \apart f$.

\iind Thus in both cases $g \apart f$.

\ind This shows that $\forall g\from de\ g \apart f$.

\ind Hence by the closest-point hypothesis (lwCPH) $f \out de$,

\ind so $d,e,f$ are contralinear,

\ind so, since $d,e,f \in Q$ and $P \apart Q$, axiom~1.6 gives $d;e;f \out P$.

This shows that $\forall P\ \forall^{\text{cl}} a,b,c\ \forall d,e,f\ (\B(a,d,b)
\and \B(a,e,c) \and \B(c,f,b) \and a,b,c \out P \imp d;e;f \out P)$. \qed }

\subhead{2.2. Ordered tuples of points}

\defn A tuple $(a_1,\ldots a_n)$ of points (with $n\ge 3$) is \i{ordered} iff
any of the following equivalent conditions holds.

\item{(a)} $\forall i:\set{2,\ldots n-1}\ \B(a_{i-1},a_i,a_{i+1})$

\item{(b)} $\forall i,j,k:\set{1,\ldots n}\ (i<j<k \imp \B(a_i,a_j,a_k))$

\item{(c)} $\forall i,j,k:\set{1,\ldots n}\ (i<j<k \OR i>j>k \iff
\B(a_i,a_j,a_k))$

\theorem 2.3.

\item{(i)} The above three conditions are equivalent.

\item{(ii)} For any $n\ge 3$, if $(a_1,\ldots a_n)$ is ordered then
$\apart\!(a_1,\ldots a_n)$.

\indentedlayout{

\proof

(i)

The implications (c)$\imp$(b) and (b)$\imp$(a) are immediate.

\under{(a)$\imp$(b)}

Assume (a).

\ind Consider the inductive hypothesis, for any $r:\set{1,\ldots n-1}$,
$$ P_r:\quad \forall i,j,k:\set{1,\ldots n}\ (i<j\le i+r \and j<k\le j+r \imp
\B(a_i,a_j,a_k)). $$

\ind $P_1$ is just (a), which we are assuming.

\ind Consider any $r\ge 1$ such that $P_r$ holds.

\iind Consider any $i,j,k:\set{1,\ldots n}$ such that $i<j\le i+r+1$ and
$j<k\le j+r+1$.

\iiind There are four cases.

\iiind Suppose $i<j\le i+r$ and $j<k\le j+r$.

\iiiind Then, by $P_r$, $\B(a_i,a_j,a_k)$ holds.

\iiind This shows that $i<j\le i+r \and j<k\le j+r \imp \B(a_i,a_j,a_k)$.

\iiind Suppose $j=i+r+1$ and $j<k\le j+r$.

\iiiind Then, by $P_r$, $\B(a_i,a_{i+1},a_j)$ and
$\B(a_{i+1},a_j,a_k)$ hold;

\iiiind so $\B_4(a_i,a_{i+1},a_j,a_k)$, so $\B(a_i,a_j,a_k)$ follows.

\iiind This shows that $j=i+r+1 \and j<k\le j+r \imp \B(a_i,a_j,a_k)$.

\iiind Suppose $i<j\le i+r$ and $k=j+r+1$.

\iiiind Then, by $P_r$, $\B(a_i,a_j,a_{k-1})$ and
$\B(a_j,a_{k-1},a_k)$ hold;

\iiiind so $\B_4(a_i,a_j,a_{k-1},a_k)$, so $\B(a_i,a_j,a_k)$.

\iiind This shows that $i<j\le i+r \and k=j+r+1 \imp \B(a_i,a_j,a_k)$.

\iiind Suppose $j=i+r+1$ and $k=j+r+1$.

\iiiind Then, by $P_r$, $\B(a_i,a_{i+1},a_j)$,
$\B(a_{i+1},a_j,a_{k-1})$ and $\B(a_j,a_{k-1},a_k)$ hold;

\iiiind so $\B_4(a_i,a_{i+1},a_j,a_{k-1})$, so $\B(a_i,a_j,a_{k-1})$,

\iiiind so $\B_4(a_i,a_j,a_{k-1},a_k)$, so $\B(a_i,a_j,a_k)$.

\iiind This shows that $j=i+r+1 \and k=j+r+1 \imp \B(a_i,a_j,a_k)$.

\iiind Thus in all cases we have $\B(a_i,a_j,a_k)$.

\iind This proves $P_{r+1}$.

\ind This shows that $\forall r\ge 1\ (P_r \imp P_{r+1})$.

\ind Then, by induction, we have $P_{n-1}$,

\ind and hence (b).

This shows that (a)$\imp$(b).

\medbreak\f

\under{(b)$\imp$(c)}

Assume (b).

\ind Consider any $i,j,k:\set{1,\ldots n}$.

\iind If $i<j<k \OR i>j>k$ then, by (b) and axiom~2.3, $\B(a_i,a_j,a_k)$.

\iind Conversely, suppose $\B(a_i,a_j,a_k)$.

\iiind Then by axiom~2.1 $\apart\!(a_i,a_j,a_k)$, so $i,j,k$ are all different.

\iiind If $j<i<k$ then by (b) $\B(a_j,a_i,a_k)$.

\iiind If $k<i<j$ then by (b) $\B(a_k,a_i,a_j)$.

\iiind If $j<k<i$ then by (b) $\B(a_j,a_k,a_i)$.

\iiind If $i<k<j$ then by (b) $\B(a_i,a_k,a_j)$.

\iiind All these four cases are contrary to $\B(a_i,a_j,a_k)$, by
theorem~2.1(vii).

\iiind So we are left with the two cases $i<j<k$ and $k<j<i$.

\iind This shows that $\B(a_i,a_j,a_k) \imp i<j<k \OR k<j<i$.

\ind This proves (c).

This shows that (b)$\imp$(c).

This completes the proof of the equivalence of (a), (b) and (c).

\medbreak

(ii)

Assume $(a_1,\ldots a_n)$ is ordered, with $n\ge 3$.

\ind Consider any $i,j:\set{1,\ldots n}$ such that $i<j$.

\iind If $i=1$ and $j=2$ then by condition~(b) $\B(a_i,a_j,a_3)$,
so $a_i \apart a_j$.

\iind If $i=1$ and $j > 2$ then by condition~(b) $\B(a_i,a_2,a_j)$, so $a_i
\apart a_j$.

\iind If $i>1$ then by condition~(b) $\B(a_1,a_i,a_j)$, so $a_i \apart a_j$.

\iind Thus in all cases $a_i \apart a_j$.

\ind This shows that $\forall i,j:\set{1,\ldots n}\ (i < j \imp a_i \apart
a_j)$.

\ind Thus $\apart\!(a_1,\ldots a_n)$.

This proves part~(ii). \qed }

\theorem 2.4.

\item{(i)} For any separate points $a,b$ and for any $n\ge 1$, there exist
points $c_1,\ldots c_n$ such that $(a,b,c_1,\ldots c_n)$ is ordered.

\item{(ii)} For any separate points $a,c$ and for any $n\ge 1$, there exist
points $b_1,\ldots b_n$ such that $(a,b_1,\ldots b_n,c)$ is ordered.

\indentedlayout{

\proof

(i)

Consider any separate points $a,b$.

\ind We prove by induction on $n$ that there exist points $c_1,\ldots c_n$ such
that $(a,b,c_1,\ldots c_n)$ is ordered.

\ind For $n=1$, by axiom~2.5 there exists $c_1$ such that $\B(a,b,c_1)$, so
$(a,b,c_1)$ is ordered.

\ind For $n=2$, by axiom~2.5 there exists $c_1$ such that $\B(a,b,c_1)$ and
$c_2$ such that $\B(b,c_1,c_2)$, so $(a,b,c_1,c_2)$ is ordered.

\ind For any $n\ge 2$, suppose there exist $c_1,\ldots c_n$ such that
$(a,b,c_1,\ldots c_n)$ is ordered.

\iind Then $\B(a,b,c_1)$ and $\B(b,c_1,c_2)$ and $\forall i:\set{2,\ldots n-1}\
\B(c_{i-1},c_i,c_{i+1})$.

\iind By axiom~2.5 choose $c_{n+1}$ such that $\B(c_{n-1},c_n,c_{n+1})$.

\iind Then $(a,b,c_1,\ldots c_{n+1})$ is ordered.

\ind This proves the inductive step, for any $n \ge 2$.

\ind Thus the inductive hypothesis holds for all $n \ge 1$.

This proves part~(i).

\medbreak

(ii)

Consider any separate points $a,c$.

\ind We prove by induction on $n$ that there exist points $b_1,\ldots b_n$ such
that $(a,b_1,\ldots b_n,c)$ is ordered.

\ind For $n=1$, by axiom~2.4 there exists $b_1$ such that $\B(a,b_1,c)$, so
$(a,b_1,c)$ is ordered.

\ind For $n=2$, by axiom~2.4 we choose $b_1$ such that $\B(a,b_1,c)$, then $b_2$
such that $\B(b_1,b_2,c)$. Then $\B_4(a,b_1,b_2,c)$, so $\B(a,b_1,b_2)$. Thus
$(a,b_1,b_2,c)$ is ordered.

\ind For any $n\ge 2$, suppose there exist $b_1,\ldots b_n$ such that
$(a,b_1,\ldots b_n,c)$ is ordered.

\iind Then $\B(a,b_1,b_2)$ and $\forall i:\set{2,\ldots n-1}\
\B(b_{i-1},b_i,b_{i+1})$ and $\B(b_{n-1},b_n,c)$.

\iind Then $b_n \apart c$; hence by axiom~2.4 choose a point $b_{n+1}$
such that $\B(b_n,b_{n+1},c)$.

\iind Then $\B_4(b_{n-1},b_n,b_{n+1},c)$, so $\B(b_{n-1},b_n,b_{n+1})$.

\iind Thus, using condition~(a), $(a,b_1,\ldots b_{n+1},c)$ is ordered.

\ind This proves the inductive step, for any $n\ge 2$.

\ind Thus the inductive hypothesis holds for all $n\ge 1$.

This proves part~(ii). \qed }

\theorem 2.5. For any $n\ge 3$, any line $l$, any ordered tuple of points
$(b_1,\ldots b_n)$ on $l$, and any point $c\from l$ such that $c \apart
b_1,\ldots b_n$, then
$$ \B(c,b_1,b_2) \OR \exists i:\set{1,\ldots n-1}\
\B(b_i,c,b_{i+1}) \OR \B(b_{n-1},b_n,c). $$

\indentedlayout{

\proof

Consider the inductive hypothesis, for any $k:\set{3,\ldots n}$,
$$ P_k:\quad \B(c,b_1,b_2)
\OR \exists i:\set{1,\ldots k-1}\ \B(b_i,c,b_{i+1}) \OR \B(b_{k-1},b_k,c). $$

First we prove $P_3$.

Since $\apart\!(b_1,b_2,c)$, axiom~2.6 gives $\B(c,b_1,b_2) \OR \B(b_1,c,b_2)
\OR \B(b_1,b_2,c)$.

Suppose $\B(b_1,b_2,c)$.

\ind Then, since $\B(b_1,b_2,b_3)$ and $c \apart b_3$,
theorem~2.1(xi) gives $\B(b_2,c,b_3) \OR \B(b_2,b_3,c)$.

This shows that $\B(b_1,b_2,c) \imp \B(b_2,c,b_3) \OR \B(b_2,b_3,c)$.

Hence $P_3$ follows.

For any $k:\set{3,\ldots n-1}$, assume $P_k$, i.e.,
$$ \B(c,b_1,b_2)
\OR \exists i:\set{1,\ldots k-1}\ \B(b_i,c,b_{i+1}) \OR \B(b_{k-1},b_k,c). $$

\ind Suppose $\B(b_{k-1},b_k,c)$.

\iind Since $\B(b_{k-1}, b_k, b_{k+1})$ and $c \apart b_{k+1}$, theorem~2.1(xi)
gives $\B(b_k,c,b_{k+1}) \OR \B(b_k,b_{k+1},c)$.

\ind This shows that $\B(b_{k-1},b_k,c) \imp \B(b_k,c,b_{k+1}) \OR
\B(b_k,b_{k+1},c)$.

\ind Hence $P_{k+1}$ follows.

This shows that $\forall k:\set{3,\ldots n-1}\ (P_k \imp P_{k+1})$.

Then by induction $P_n$ holds, and the theorem is proved. \qed }

\defn $S_n$ is the group of permutations of $\set{1,\ldots n}$. For any
permutation $\pi: S_n$, the \i{reverse} permutation $\bar\pi: S_n$ is defined by
$$ \forall i:\set{1,\ldots n}\ \bar\pi(i) = \pi(n+1-i). $$

\theorem 2.6. For any $n\ge 3$, any line $l$, and any separate points
$a_1,\ldots a_n \from l$, there exist exactly two permutations $\pi: S_n$ such
that $(a_{\pi(1)},\ldots a_{\pi(n)})$ is ordered; these two permutations are
reverses of each other.

\indentedlayout{

\proof

\claim1{for any $\pi: S_n$, if $(a_{\pi(1)},\ldots a_{\pi(n)})$ is ordered
then so is $(a_{\bar\pi(1)},\ldots a_{\bar\pi(n)})$}

Consider any $\pi: S_n$ such that $(a_{\pi(1)},\ldots a_{\pi(n)})$ is ordered.

\ind Consider any $i:\set{2,\ldots n-1}$.

\iind Since $(a_{\pi(1)},\ldots a_{\pi(n)})$ is ordered,
$\B(a_{\pi(n-i)}, a_{\pi(n-i+1)}, a_{\pi(n-i+2)})$,

\iind so by axiom~2.3
$\B(a_{\pi(n-i+2)}, a_{\pi(n-i+1)}, a_{\pi(n-i)})$,

\iind which may be rewritten as
$\B(a_{\bar\pi(i-1)}, a_{\bar\pi(i)}, a_{\bar\pi(i+1)})$.

\ind This shows that $(a_{\bar\pi(1)},\ldots a_{\bar\pi(n)})$ is ordered.

This proves claim~1.

\medbreak

\claim2{there exists $\pi: S_n$ such that $(a_{\pi(1)}, \ldots a_{\pi(n)})$
is ordered}

Consider the inductive hypothesis, for any $k:\set{3,\ldots n}$,
$$ P_k:\quad \exists\pi: S_k\ (a_{\pi(1)}, \ldots
a_{\pi(k)}) \text{ is ordered}. $$

$P_3$ is given by axiom~2.6.

For any $k:\set{3,\ldots n-1}$, assume $P_k$.

\ind Choose a permutation $\pi: S_k$ such that $(a_{\pi(1)}, \ldots a_{\pi(k)})$
is ordered.

\ind Hence by theorem~2.5
$$ \B(a_{k+1}, a_{\pi(1)}, a_{\pi(2)}) \OR
\exists i:\set{1,\ldots k-1}\ \B(a_{\pi(i)}, a_{k+1}, a_{\pi(i+1)}) \OR
\B(a_{\pi(k-1)}, a_{\pi(k)}, a_{k+1}). $$

\ind Suppose $\B(a_{k+1}, a_{\pi(1)}, a_{\pi(2)})$.

\iind Define a permutation $\pi':S_{k+1}$ by
$$ \pi'(1)=k+1, \qquad \forall j:\set{2,\ldots k+1}\ \pi'(j) = \pi(j-1). $$

\iind Then $\B(a_{\pi'(1)},a_{\pi'(2)},a_{\pi'(3)})$,

\iind so $(a_{\pi'(1)},\ldots a_{\pi'(k+1)})$ is ordered,

\iind so $P_{k+1}$ holds.

\ind This shows that $\B(a_{k+1}, a_{\pi(1)}, a_{\pi(2)}) \imp P_{k+1}$.

\ind Suppose $\exists i:\set{1,\ldots k-1}\ \B(a_{\pi(i)}, a_{k+1},
a_{\pi(i+1)})$.

\iind Choose such an $i$.

\iind Define a permutation $\pi':S_{k+1}$ by
$$ \forall j:\set{1,\ldots i}\ \pi'(j) = \pi(j),
\quad
\pi'(i+1) = k+1,
\quad
\forall j:\set{i+2,\ldots k+1}\ \pi'(j) = \pi(j-1).
$$

\iind This gives $\B(a_{\pi'(i)}, a_{\pi'(i+1)}, a_{\pi'(i+2)})$.

\iind If $i > 1$ then from $\B(a_{\pi(i)}, a_{k+1}, a_{\pi(i+1)})$ and
$\B(a_{\pi(i-1)}, a_{\pi(i)}, a_{\pi(i+1)})$ it follows that $\B_4(a_{\pi(i-1)},
a_{\pi(i)}, a_{k+1}, a_{\pi(i+1)})$, so $\B(a_{\pi(i-1)}, a_{\pi(i)}, a_{k+1})$,
i.e., $\B(a_{\pi'(i-1)}, a_{\pi'(i)}, a_{\pi'(i+1)})$.

\iind If $i < k-1$ then from $\B(a_{\pi(i)}, a_{k+1}, a_{\pi(i+1)})$ and
$\B(a_{\pi(i)}, a_{\pi(i+1)}, a_{\pi(i+2)})$ it follows that $\B_4(a_{\pi(i)},
a_{k+1}, a_{\pi(i+1)}, a_{\pi(i+2)})$, so $\B(a_{k+1}, a_{\pi(i+1)},
a_{\pi(i+2)})$, i.e., $\B(a_{\pi'(i+1)}, a_{\pi'(i+2)}, a_{\pi'(i+3)})$.

\iind This verifies that $(a_{\pi'(1)},\ldots a_{\pi'(k+1)})$ is ordered,

\iind so $P_{k+1}$ holds.

\ind This shows that $\exists i:\set{1,\ldots k-1}\ \B(a_{\pi(i)}, a_{k+1},
a_{\pi(i+1)}) \imp P_{k+1}$.

\ind Suppose $\B(a_{\pi(k-1)}, a_{\pi(k)}, a_{k+1})$.

\iind Define a permutation $\pi':S_{k+1}$ by
$$ \forall j:\set{1,\ldots k}\ \pi'(j) = \pi(j), \quad \pi'(k+1) = k+1. $$

\iind Then $\B(a_{\pi'(k-1)},a_{\pi'(k)},a_{\pi'(k+1)})$,

\iind so $(a_{\pi'(1)},\ldots a_{\pi'(k+1)})$ is ordered,

\iind so $P_{k+1}$ holds.

\ind This shows that $\B(a_{\pi(k-1)}, a_{\pi(k)}, a_{k+1}) \imp P_{k+1}$.

\ind Thus in each case $P_{k+1}$ holds.

This shows that $\forall k:\set{3,\ldots n-1}\ (P_k \imp P_{k+1})$.

Thus by induction $P_n$ holds, proving claim~2.

\medbreak

\claimB3{for any $\pi,\sigma: S_n$, if $(a_{\pi(1)},\ldots a_{\pi(n)})$ and
$(a_{\sigma(1)},\ldots a_{\sigma(n)})$ are ordered then}{$\pi=\sigma$ or
$\pi=\bar\sigma$}

Consider any permutations $\pi,\sigma: S_n$ such that $(a_{\pi(1)},\ldots
a_{\pi(n)})$ and $(a_{\sigma(1)},\ldots a_{\sigma(n)})$ are ordered.

\ind Choose a permutation $\tau: S_n$ by
$$ \tau = \cases{\sigma & if $\sigma\inv(\pi(1)) < \sigma\inv(\pi(2))$ \cr
\bar\sigma & if $\sigma\inv(\pi(1)) > \sigma\inv(\pi(2))$.} $$

\ind Then by claim~1 $(a_{\tau(1)},\ldots a_{\tau(n)})$ is ordered, and
$\tau\inv(\pi(1)) < \tau\inv(\pi(2))$.~(1)

\ind Moreover, for any $j \ge 3$, we have $1<2<j$ and so $\B(a_{\pi(1)},
a_{\pi(2)}, a_{\pi(j)})$ and so
$$ \tau\inv(\pi(1)) < \tau\inv(\pi(2)) < \tau\inv(\pi(j)) $$
(we can rule out $\tau\inv(\pi(1)) > \tau\inv(\pi(2)) > \tau\inv(\pi(j))$ by
(1)).

\ind Combining this with (1) gives
$\forall j \ge 2\ \tau\inv(\pi(1)) < \tau\inv(\pi(j))$.~(2)

\ind Furthermore, for any $i,j:\set{1,\ldots n}$ such that $1<i<j$, we have
$\B(a_{\pi(1)},a_{\pi(i)},a_{\pi(j)})$ and so
$$ \tau\inv(\pi(1)) < \tau\inv(\pi(i)) < \tau\inv(\pi(j)) \eqno(3)$$
(we can rule out $\tau\inv(\pi(1)) > \tau\inv(\pi(i)) > \tau\inv(\pi(j))$ by
(2)).

\ind Combining (2) and (3) gives
$\forall i,j:\set{1,\ldots n}\ (i<j \imp \tau\inv(\pi(i)) < \tau\inv(\pi(j)))$,

\ind and hence $\tau\inv \circ \pi$ is the identity permutation.

\ind Thus $\pi=\tau$, and so $\pi=\sigma$ or $\pi=\bar\sigma$.

This proves the claim.

\medskip\f
The theorem follows from the three claims. \qed }

\theorem 2.7. (Recall the \ic{infinitely many} quantifier defined in \S0.4.)

\item{(i)} $\forall l\ \exists^\infty a\ a \in l$

\item{(ii)} $\forall a\ \exists^\infty l\ a \in l$

\item{(iii)} $\forall l\ \exists^\infty P\ l \liesin P$

\item{(iv)} $\forall P\ \exists^\infty a\ a \in P$

\item{(v)} $\forall P\ \forall a\from P\ \exists^\infty l\ (a \in l \and
l \liesin P)$

\item{(vi)} there exist infinitely many points, lines and planes.

\medskip\f
(Note that part~(i) provides the condition $\forall l\ \exists^\# a,b,c\ a,b,c
\in l$ needed for applying theorem~1.13.)

\indentedlayout{

\proof

(i)

Consider any line $l$.

\ind Consider any $n\ge 1$.

\iind Choose points $b,c\from l$ such that $b \apart c$.

\iind By theorem~2.4(ii), choose points $a_1,\ldots a_n$ such that
$(b,a_1,\ldots a_n,c)$ is ordered.

\iind By theorem~2.3(ii) $\apart\!(b,a_1,\ldots a_n,c)$,

\iind so $\apart\!(a_1,\ldots a_n)$.

\iind Also, by axiom~2.2, $a_1,\ldots a_n \in l$.

\ind This shows that $\exists^\infty a\ a \in l$.

This shows that $\forall l\ \exists^\infty a\ a \in l$.

\medbreak

(ii)

Consider any point $a$.

\ind Consider any $n\ge 1$.

\iind By theorem~1.10(iii) choose a line $m$ such that $a \out m$.

\iind Choose points $b,c\from m$ such that $b \apart c$.

\iind By theorem~2.4(ii), choose points $d_1,\ldots d_n$ such that
$(b,d_1,\ldots d_n,c)$ is ordered.

\iind By theorem~2.3(ii) $\apart\!(b,d_1,\ldots d_n,c)$.

\iind Also, $d_1,\ldots d_n\in m$ but $a \out m$, so $a \apart d_1,\ldots d_n$.

\iind Choose lines $l_1,\ldots l_n$ as $ad_1,\ldots ad_n$ respectively.

\iind Since $a \in l_1,\ldots l_n$ but $a \out m$, it follows that $l_1,\ldots
l_n \apart m$.

\iind Consider any unequal $i,j:\set{1,\ldots n}$.

\iiind Since $d_i \apart d_j$, $l_i \apart m$, and $d_i,d_j \in m$, axiom~1.3
gives $d_i;d_j \out l_i$,

\iiind but in fact $d_i \in l_i$, so $d_j \out l_i$;

\iiind and $d_j \in l_j$, so $l_i \apart l_j$.

\iind This shows that $\apart\!(l_1,\ldots l_n)$.

\ind This shows that $\exists^\infty l\ a \in l$.

This shows that $\forall a\ \exists^\infty l\ a \in l$.

\medbreak

(iii)

Consider any line $l$.

\ind Consider any $n\ge 1$.

\iind By theorem~1.20(ii) choose a line $m$ that is skew to $l$.

\iind By part~(i), choose separate points $a_1,\ldots a_n \in m$.

\iind By theorem~1.20(iii) $a_1,\ldots a_n \out l$.

\iind Choose points $b,c \from l$ such that $b \apart c$.

\iind For each $i:\set{1,\ldots n}$, $a_i \out l=bc$, so $a_i,b,c$ are
contralinear, so choose the plane $P_i \equiv a_ibc$.

\iind Then $l \liesin P_1,\ldots P_n$.

\iind Consider any unequal $i,j:\set{1,\ldots n}$.

\iiind Then, since $l$ and $m$ are skew, $b,c,a_i,a_j$ are contraplanar,

\iiind so $a_i \out a_jbc \equiv P_j$,

\iiind but $a_i \in P_i$,

\iiind so $P_i \apart P_j$.

\iind This shows that $\apart\!(P_1,\ldots P_n)$.

\ind This shows that $\exists^\infty P\ l \liesin P$.

This shows that $\forall l\ \exists^\infty P\ l \liesin P$.

\medbreak

(iv)

Consider any plane $P$.

\ind Choose contralinear points $b,c,d\from P$.

\ind Then $b \apart c$,

\ind so choose a line $l \equiv bc \liesin P$.

\ind Consider any $n \ge 1$.

\iind By part~(i), choose separate points $a_1,\ldots a_n \in l$.

\iind Then $a_1,\ldots a_n \in P$.

\ind This shows that $\exists^\infty a\ a \in P$.

This shows that $\forall P\ \exists^\infty a\ a \in P$.

\medbreak

(v)

Consider any plane $P$ and any point $a\from P$.

\ind Consider any $n\ge 1$.

\iind By theorem~1.10(iv) choose a line $m\liesin P$ such that $a \out m$.

\iind By part~(i) of this theorem choose separate points $b_1,\ldots b_n \in m$.

\iind We know $a \out m$, so $a \apart b_1,\ldots b_n$.

\iind Choose lines $l_1,\ldots l_n$ as $ab_1,\ldots ab_n$ respectively.

\iind Since $a \in l_1,\ldots l_n$ but $a \out m$, it follows that $l_1,\ldots
l_n \apart m$.

\iind Also, since $b_1,\ldots b_n \in m \liesin P$, it follows that
$l_1\ldots l_n \liesin P$.

\iind Consider any unequal $i,j:\set{1,\ldots n}$.

\iiind Since $b_i \apart b_j$, $l_i \apart m$, and $b_i,b_j \in m$, axiom~1.3
gives $b_i;b_j \out l_i$,

\iiind but in fact $b_i \in l_i$, so $b_j \out l_i$;

\iiind and $b_j \in l_j$, so $l_i \apart l_j$.

\iind This shows that $\apart\!(l_1,\ldots l_n)$.

\ind This shows that $\exists^\infty l\ (a \in l \and l \liesin P)$.

This shows that $\forall P\ \forall a\from P\ \exists^\infty l\ (a \in l \and l
\liesin P)$.

(vi)

By theorem~1.17(ii) there exists a line.

By part~(i) there are infinitely many points on this line,

and by part~(iii) there are infinitely many planes containing this line.

By theorem~1.17(i) there exists a point,

and by part~(ii) there infinitely many lines containing this point. \qed }

\theorem 2.8.

\item{(i)} For any $k \ge 1$, $\forall^\# l,m\ \forall^\# a_1,\ldots a_k\from
l\ \exists i:\set{1,\ldots k}\ a_1,\ldots \widehat{a_i},\ldots a_k \out m$

\item{(ii)} For any $k \ge 1$, $\forall P\ \forall l\ (l \liesout P
\imp \forall^\# a_1,\ldots a_k\from
l\ \exists i:\set{1,\ldots k}\ a_1,\ldots \widehat{a_i},\ldots a_k \out P)$

\item{(iii)} For any $n\ge 0$, $\forall^\#a,c\ \forall l_1,\ldots l_n \apart ac\
\exists^\infty b\ (\B(a,b,c) \and b \out l_1,\ldots l_n)$

\item{(iv)} For any $n\ge 0$, $\forall^\#a,c\ \forall P_1,\ldots P_n\ (ac
\liesout P_1,\ldots P_n \imp \exists^\infty b\ (\B(a,b,c) \and \newline {b \out
P_1,\ldots P_n}))$

\item{(v)} For any $n\ge 0$, $\forall P\ \forall l_1,\ldots l_n\
\exists^\infty a \from P\ a \out l_1,\ldots l_n$

\medskip\f
(Recall that \ic{$a_1,\ldots \widehat{a_i},\ldots a_k$} means $a_1,\ldots a_k$
with $a_i$ omitted.)

\indentedlayout{

\proof

(i)

Consider any separate lines $l,m$.

\ind Define, for any $k \ge 1$, the inductive hypothesis $Q_k$ as \newline
$\forall^\# a_1,\ldots a_k\from l\ \exists i:\set{1,\ldots k}\ a_1,\ldots
\widehat{a_i},\ldots a_k \out m$.

\ind Then $Q_1$ is vacuously true.

\ind Consider any $k\ge 1$ such that $Q_k$ holds.

\iind Consider any separate points $a_1,\ldots a_{k+1} \from l$.

\iiind Since $l \apart m$ axiom~1.3 gives $a_1;a_2 \out m$.

\iiind Suppose $a_1 \out m$.

\iiiind Define $b_1,\ldots b_k \equiv a_2,\ldots a_{k+1}$ respectively.

\iiiind By $Q_k$ choose $j:\set{1,\ldots k}$ such that $b_1,\ldots
\widehat{b_j}, \ldots b_k \out m$.

\iiiind Thus $a_1,\ldots \widehat{a_i},\ldots a_{k+1} \out m$, where $i = j+1$.

\iiiind Thus $\exists i:\set{1,\ldots k+1}\ a_1,\ldots \widehat{a_i},\ldots
a_{k+1} \out m$.

\iiind This shows that $a_1 \out m \imp
\exists i:\set{1,\ldots k+1}\ a_1,\ldots \widehat{a_i},\ldots
a_{k+1} \out m$.

\iiind Suppose $a_2 \out m$.

\iiiind Define $b_1,\ldots b_k \equiv a_1,a_3,\ldots a_{k+1}$ respectively.

\iiiind By $Q_k$ choose $j:\set{1,\ldots k}$ such that $b_1,\ldots
\widehat{b_j}, \ldots b_k \out m$.

\iiiind Thus $a_1,\ldots \widehat{a_i},\ldots a_{k+1} \out m$, where $i = j+1$
if $j > 1$ and $i = 1$ if $j = 1$.

\iiiind Thus $\exists i:\set{1,\ldots k+1}\ a_1,\ldots \widehat{a_i},\ldots
a_{k+1} \out m$.

\iiind This shows that $a_2 \out m \imp \exists i:\set{1,\ldots k+1}\ a_1,\ldots
\widehat{a_i},\ldots a_{k+1} \out m$.

\iiind Thus in both cases $\exists i:\set{1,\ldots k+1}\ a_1,\ldots
\widehat{a_i},\ldots a_{k+1} \out m$.

\iind This proves $Q_{k+1}$.

\ind This shows that $\forall k\ge 1\ (Q_k \imp Q_{k+1})$.

\ind Hence by induction $\forall k\ge 1\ Q_k$.

Hence, for any $k \ge 1$, $\forall^\# l,m\ \forall^\# a_1,\ldots a_k\from l\
\exists i:\set{1,\ldots k}\ a_1,\ldots \widehat{a_i},\ldots a_k \out m$.

\medbreak

(ii) is proved identically to (i), except using the criterion $\forall^\#
a,b\from l\ a;b \out P$ for $l \liesout P$ instead of axiom~1.3.

\medbreak

(iii)

Consider any separate points $a,c$ and any lines $l_1,\ldots l_n \apart bc$.

\ind Define an inductive hypothesis $P_{rk}$, for any $r:\set{0,\ldots n}$ and
$k \ge 1$, as \newline $\exists^\# b_1,\ldots b_k\ (\forall i:\set{1,\ldots k}\
\B(a,b_i,c) \and b_1,\ldots b_k \out l_1,\ldots l_r)$.

\ind Theorem~2.4(ii) gives $\forall k\ge 1\ P_{0k}$.

\ind Consider any $r:\set{0,\ldots n-1}$ and $k \ge 1$ such that $P_{r,k+1}$
holds.

\iind By $P_{r,k+1}$ choose separate points $b_1,\ldots b_{k+1}$ such that
$\B(a,b_1,c)$, \dots $\B(a,b_{k+1},c)$ and $b_1,\ldots b_{k+1}\out l_1,\ldots
l_r$.

\iind Then $b_1,\ldots b_{k+1} \in ac$, so since $l_{r+1} \apart ac$ axiom~1.3
gives $b_1;b_{k+1} \out l_{r+1}$.

\iind Suppose $b_1 \out l_{r+1}$.

\iiind Define $e_1,\ldots e_k \equiv b_2,\ldots b_{k+1}$ respectively.

\iiind By part~(i) choose $j:\set{1,\ldots k}$ such that $e_1,\ldots
\widehat{e_j}, \ldots e_k \out l_{r+1}$.

\iiind This means $b_1,\ldots \widehat{b_i}, \ldots b_{k+1} \out l_{r+1}$, where
$i = j+1$,

\iiind so $b_1,\ldots \widehat{b_i}, \ldots b_{k+1} \out l_1,\ldots l_{r+1}$.

\iiind Thus $P_{r+1,k}$ holds.

\iind This shows that $b_1 \out l_{r+1} \imp P_{r+1,k}$.

\iind Suppose $b_{k+1} \out l_{r+1}$.

\iiind By part~(i) choose $i:\set{1,\ldots k}$ such that $b_1,\ldots
\widehat{b_i}, \ldots b_k \out l_{r+1}$.

\iiind Then $b_1,\ldots \widehat{b_i}, \ldots b_{k+1} \out l_1,\ldots
l_{r+1}$.

\iiind Thus $P_{r+1,k}$ holds.

\iind This shows that $b_{k+1} \out l_{r+1} \imp P_{r+1,k}$.

\iind Thus in both cases $P_{r+1,k}$ holds.

\ind This shows that $\forall r:\set{0,\ldots n-1}\ \forall k\ge 1\ (P_{r,k+1}
\imp P_{r+1,k})$.

\ind For any $k\ge 1$, we have $P_{0,n+k}$, so by induction $P_{nk}$.

This shows that, for any $n\ge 0$, $\forall^\#a,c\ \forall l_1,\ldots l_n \apart
ac\ \exists^\infty b\ (\B(a,b,c) \and b \out l_1,\ldots l_n)$.

\medbreak

(iv) is proved identically to (iii), except using the criterion $\forall^\#
a,b\from l\ a;b \out P$ for $l \liesout P$ instead of axiom~1.3.

\medbreak

(v)

Consider any $n\ge 0$, any plane $P$, and any lines $l_1,\ldots l_n$.

\ind By axiom~1.7 choose a point $b \in P$.

\ind By theorem~2.7(v) choose separate lines $m_1,\ldots m_{n+1}\liesin P$
such that $b \in m_1,\ldots m_{n+1}$.

\ind By theorem~0.4 choose $i:\set{1,\ldots n+1}$ such that $m_i \apart
l_1,\ldots l_n$.

\ind Choose $c \from m_i$ such that $b \apart c$.

\ind By part~(iii) $\exists^\infty a\ (\B(b,a,c) \and a \out l_1,\ldots l_n)$.

\ind But $\forall a\ (\B(b,a,c) \imp a \in P)$,

\ind so $\exists^\infty a\from P\ a \out l_1,\ldots l_n$.

This shows that, for any $n\ge 0$, $\forall P\ \forall l_1,\ldots l_n\
\exists^\infty a \from P\ a \out l_1,\ldots l_n$. \qed }

\theorem 2.9.

\item{(i)} For any $n\ge 1$, $\forall a,b_1,\ldots b_n\ (a \apart
b_1,\ldots b_n \imp \exists P\ (a \in P \and b_1,\ldots b_n \out P))$

\item{(ii)} For any $n\ge 1$, $\forall l\ \forall b_1,\ldots b_n\out l\
\exists P\ (l \liesin P \and b_1,\ldots b_n \out P)$

\indentedlayout{

\proof I shall prove (ii) first, then infer (i) from it.

(ii)

Consider any $n\ge 1$, any line $l$, and any points $b_1,\ldots b_n\out l$.

\ind Choose separate points $c,d \from l$.

\ind Thus, for each $i:\set{1,\ldots n}$, $b_i,c,d$ are contralinear.

\ind Choose the planes $Q_1,\ldots Q_n$ as $b_1cd,\ldots b_ncd$ respectively.

\ind By theorem~2.7(iii) choose a plane $P$ such that $l \liesin P$ and $P
\apart Q_1,\ldots Q_n$.

\ind For each $i:\set{1,\ldots n}$, by axiom~1.6 $b_i;c;d \out P$, but in
fact $c,d \in l \liesin P$, so $b_i \out P$.

\ind Thus $\exists P\ (l \liesin P \and b_1,\ldots b_n \out P)$.

This shows that, for any $n\ge 1$, $\forall l\ \forall b_1,\ldots b_n\out l\
\exists P\ (l \liesin P \and b_1,\ldots b_n \out P)$.

\medbreak

(i)

Consider any $n\ge 1$ and any points $a,b_1,\ldots b_n$ such that $a \apart
b_1,\ldots b_n$.

\ind By theorem~2.7(ii) choose a line $l$ such that $a \in l$ and $l \apart
ab_1,\ldots ab_n$.

\ind Consider any $i:\set{1,\ldots n}$.

\iind By axiom~1.3 $a;b_i \out l$,

\iind so in fact $b_i \out l$.

\ind This shows that $b_1,\ldots b_n \out l$.

\ind By part~(ii) choose a plane $P$ such that $l\liesin P$ and $b_1,\ldots b_n
\out P$.

\ind Then $a \in l \liesin P$.

\ind Thus $\exists P\ (a \in P \and b_1,\ldots b_n \out P)$.

This shows that, for any $n\ge 1$, $\forall a,b_1,\ldots b_n\ (a \apart
b_1,\ldots b_n \imp \exists P\ (a \in P \and b_1,\ldots b_n \out P))$. \qed }

\theorem 2.10.

\item{(i)} For any $n\ge 0$, $\forall P_1,\ldots P_n\ \exists a\ a \out
P_1,\ldots P_n$

\item{(ii)} For any $m,n\ge 0$, $\forall P_1,\ldots P_n\ \forall l_1,\ldots l_m\
\exists a\ a \out P_1,\ldots P_n,l_1,\ldots l_m$

\indentedlayout{

\proof

(i)

For $n=0$ the statement is vacuous.

For any $n \ge 1$, consider any planes $P_1,\ldots P_n$.

\ind Define an inductive hypothesis, $I_k$, for any $k:\set{1,\ldots n}$, as
$\exists a\ a \out P_1,\ldots P_k$.

\ind By theorem~1.4(iv) $I_1$ holds.

\ind Consider any $k:\set{1,\ldots n-1}$ such that $I_k$ holds.

\iind Thus choose a point $a \out P_1,\ldots P_k$.

\iind By axiom~1.7 choose contralinear points $b,c,d \from P_1$.

\iind Then $a,b,c,d$ are contraplanar and $ab,ac,ad \liesout P_1,\ldots P_k$.

\iind By theorem~2.8(iv) choose a point $b'$ such that $\B(a,b',b)$ and $b' \out
P_2,\ldots P_k$, and a point $c'$ such that $\B(a,c',c)$ and $c' \out P_2,\ldots
P_k$, and a point $d'$ such that $\B(a,d',d)$ and $d' \out P_2,\ldots P_k$.

\iind Now $ab \meets_b P_1$ and $ac \meets_c P_1$ and $ad \meets_d P_1$,

\iind so $b',c',d' \out P_1$.

\iind The points $a,b,c$ are contralinear,

\iind so $c \out ab = ab'$,

\iind so $b' \out ac = ac'$,

\iind so $a,b',c'$ are contralinear,

\iind so, since $a \in abc$ and $b' \in ab \liesin abc$ and $c' \in ac \liesin
abc$, this gives $ab'c' = abc$.

\iind Moreover, $a,c,d$ are contralinear, so $d \out ac = ac'$,

\iind so $c' \out ad = ad'$,

\iind so $a,c',d$ and $a,c',d'$ are contralinear,

\iind so, since $a,c' \in ac'd$ and $d' \in ad \liesin ac'd$, this gives $ac'd'
= ac'd$.

\iind Then $d \out abc = ab'c'$,

\iind so $b' \out ac'd = ac'd'$,

\iind so $a,b',c',d'$ are contraplanar,

\iind so $a;b';c';d' \out P_{k+1}$.

\iind Choose $e$ as $a$ or $b'$ or $c'$ or $d'$ such that $e \out P_{k+1}$.

\iind Then $\exists e\ e \out P_1,\ldots P_{k+1}$, i.e., $I_{k+1}$.

\ind This shows that $\forall k:\set{1,\ldots n-1}\ (I_k \imp I_{k+1})$.

\ind Hence by induction $I_n$.

This shows that, for any $n\ge 0$, $\forall P_1,\ldots P_n\ \exists a\ a \out
P_1,\ldots P_n$.

\medbreak

(ii)

Consider any $m,n \ge 0$, any planes $P_1,\ldots P_n$, and any lines $l_1,\ldots
l_m$.

\ind By theorem~2.7(iii) choose planes $Q_1,\ldots Q_m$ such that $l_1 \liesin
Q_1$, \dots\ $l_m \liesin Q_m$.

\ind By part~(i) choose a point $a \out P_1,\ldots P_n,Q_1,\ldots Q_m$.

\ind Then $a \out l_1,\ldots l_m$.

\ind Thus $\exists a\ a \out P_1,\ldots P_n,l_1,\ldots l_m$.

This shows that, for any $m,n\ge 0$, $\forall P_1,\ldots P_n\ \forall l_1,\ldots
l_m\ \exists a\ a \out P_1,\ldots P_n,l_1,\ldots l_m$. \qed }

\theorem 2.11. For any $n\ge 1$, $\forall l\ \forall a_1,\ldots a_n\from l\
\exists b,c \from l\ \forall i:\set{1,\ldots n}\ \B(b,a_i,c)$

\indentedlayout{

\proof

Consider any line $l$.

\ind Consider the inductive hypothesis (for $n\ge 1$)
$$ P_n:\quad \forall a_1,\ldots a_n\from l\
\exists b,c \from l\ \forall i:\set{1,\ldots n}\ \B(b,a_i,c). $$

\ind Consider any point $a_1\from l$.

\iind By theorem~1.4(i) choose a point $b\from l$ such that $b \apart a_1$.

\iind By axiom~2.5 choose a point $c$ such that $\B(b,a_1,c)$.

\iind Then $c \in l$.

\iind Thus $\exists b,c\from l\ \B(b,a_1,c)$.

\ind This shows $P_1$. (1)

\ind Consider any $n\ge 1$ and suppose $P_n$.

\iind Consider any points $a_1,\ldots a_{n+1}\from l$.

\iiind By $P_n$ choose points $b,c\from l$ such that $\forall i:\set{1,\ldots
n}\ \B(b,a_i,c)$.

\iiind Then $b \apart c$.

\iiind Choose a point $d$ such that $\B(d,b,c)$ and a point $e$ such that
$\B(b,c,e)$.

\iiind Then $d,e \in l$.

\iiind By theorem~2.1(vi) $\B(d,b,a_{n+1}) \OR \B(a_{n+1},c,e)$. (2)

\iiind Suppose $\B(d,b,a_{n+1})$.

\iiiind Choose a point $f$ such that $\B(c,e,f)$.

\iiiind Then $f \in l$.

\iiiind By $\B(b,c,e)$ and theorem~2.1(vi), $\B(b,c,a_{n+1}) \OR
\B(a_{n+1},e,f)$. (3)

\iiiind Suppose $\B(b,c,a_{n+1})$.

\iiiiind Choose a point $g$ such that $\B(c,a_{n+1},g)$.

\iiiiind Then $g \in l$.

\iiiiind Since $\B(b,c,a_{n+1})$ and $\B(c,a_{n+1},g)$, we have
$\B_4(b,c,a_{n+1},g)$, so $\B(b,c,g)$.

\iiiiind Consider any $i:\set{1,\ldots n}$.

\iiiiiind Since $\B(b,a_i,c)$ and $\B(b,c,g)$, we have $\B_4(b,a_i,c,g)$,
so $\B(b,a_i,g)$.

\iiiiind This shows that $\forall i:\set{1,\ldots n}\ \B(b,a_i,g)$.

\iiiiind Since $\B(b,c,a_{n+1})$ and $\B(c,a_{n+1},g)$ we have
$\B_4(b,c,a_{n+1},g)$,

\iiiiind so $\B(b,a_{n+1},g)$,

\iiiiind and hence $\forall i:\set{1,\ldots n+1}\ \B(b,a_i,g)$.

\iiiiind Thus $\exists b,c\from l\ \forall i:\set{1,\ldots n+1}\ \B(b,a_i,c)$.

\iiiind This shows that $\B(b,c,a_{n+1}) \imp
\exists b,c\from l\ \forall i:\set{1,\ldots n+1}\ \B(b,a_i,c)$. (4)

\iiiind Suppose $\B(a_{n+1},e,f)$.

\iiiiind Consider any $i:\set{1,\ldots n}$.

\iiiiiind Since $\B(b,a_i,c)$ and $\B(b,c,e)$, we have $\B_4(b,a_i,c,e)$, so
$\B(b,a_i,e)$.

\iiiiind This shows that $\forall i:\set{1,\ldots n}\ \B(b,a_i,e)$. (5)

\iiiiind Since $\B(d,b,c)$ and $\B(b,c,e)$, we have $\B_4(d,b,c,e)$,
so $\B(d,b,e)$.

\iiiiind Since $\B(b,c,e)$ and $\B(c,e,f)$, we have $\B_4(b,c,e,f)$, so
$\B(b,e,f)$.

\iiiiind Since $\B(d,b,a_{n+1})$, $\B(a_{n+1},e,f)$ and $\B(b,c,e)$,
we have $\apart\!(b,a_{n+1},e)$,

\iiiiind so by axiom~2.6 $\B(b,a_{n+1},e) \OR \B(a_{n+1},e,b) \OR
\B(e,b,a_{n+1})$.

\iiiiind But, since $\B(a_{n+1},e,f)$ and $\B(b,e,f)$, theorem~2.1(ix) gives
$\NOT \B(a_{n+1},e,b)$;

\iiiiind and, since $\B(d,b,a_{n+1})$ and $\B(d,b,e)$, theorem~2.1(ix) gives
$\NOT \B(e,b,a_{n+1})$.

\iiiiind So we must have $\B(b,a_{n+1},e)$.

\iiiiind Together with (5) this gives $\forall i:\set{1,\ldots n+1}\
\B(b,a_i,e)$.

\iiiiind Thus $\exists b,c\from l\ \forall i:\set{1,\ldots n+1}\
\B(b,a_i,c)$.

\iiiind This shows that $\B(a_{n+1},e,f) \imp \exists b,c\from l\ \forall
i:\set{1,\ldots n+1}\ \B(b,a_i,c)$. (6)

\iiiind From (3), (4) and (6),
$\exists b,c\from l\ \forall i:\set{1,\ldots n+1}\ \B(b,a_i,c)$.

\iiind This shows that $\B(d,b,a_{n+1}) \imp \exists b,c\from l\ \forall
i:\set{1,\ldots n+1}\ \B(b,a_i,c)$. (7)

\iiind Similarly, $\B(a_{n+1},c,e) \imp \exists b,c\from l\ \forall
i:\set{1,\ldots n+1}\ \B(b,a_i,c)$. (8)

\iiind From (2), (7) and (8), $\exists b,c\from l\ \forall
i:\set{1,\ldots n+1}\ \B(b,a_i,c)$.

\iind This shows that $\forall a_1,\ldots a_{n+1}\from l\ \exists b,c\from l\
\forall i:\set{1,\ldots n+1}\ \B(b,a_i,c)$,

\iind i.e., $P_{n+1}$.

\ind This shows that $\forall n\ge 1\ (P_n \imp P_{n+1})$. (9)

\ind By induction from (1) and (9), $\forall n\ge 1\ P_n$,

\ind i.e., $\forall n\ge 1\ \forall a_1,\ldots a_n\from l\
\exists b,c \from l\ \forall i:\set{1,\ldots n}\ \B(b,a_i,c)$.

This shows that, for any $n\ge 1$, $\forall l\ \forall a_1,\ldots a_n\from l\
\exists b,c \from l\ \forall i:\set{1,\ldots n}\ \B(b,a_i,c)$. \qed }

\subhead{2.3. Two-dimensional forms of Pasch's axiom}

\theorem 2.12. (2D form of axiom~2.8.)
$$ \forall P\ \forall l\liesin P\ \forall a,b,c\from P\
(a,b,c \out l \and \exists d\from l\ \B(a,d,b) \imp
\exists e\from l\ \B(a,e,c) \OR \exists f\from l\ \B(c,f,b)) $$

\indentedlayout{

\proof

Consider any plane $P$, any line $l\liesin P$, and any points $a,b,c\from P$
such that $a,b,c \out l$ and $\exists d\from l\ \B(a,d,b)$.

\ind Choose a point $d\from l$ such that $\B(a,d,b)$.

\ind By theorem~1.4(iv) choose a point $g \out P$.

\ind Then $g \out l$,

\ind so by theorem~1.11(i) choose the plane $Q$ such that $g \in Q$ and
$l \liesin Q$.

\ind Since $g \in Q$ and $g \out P$, $P \apart Q$,

\ind so $P \meets_l Q$. (1)

\ind Since $a,b,c \in P$ and $a,b,c \out l$, (1) gives $a,b,c \out Q$.

\ind We also have $d \in l\liesin Q$.

\ind Applying axiom~2.8 to $Q$,
$\exists e\from Q\ \B(a,e,c) \OR \exists f\from Q\ \B(c,f,b)$. (2)

\ind Suppose $\exists e\from Q\ \B(a,e,c)$.

\iind Choose a point $e\from Q$ such that $\B(a,e,c)$.

\iind Axioms~2.1 and 2.2 then give $a \apart c$ and $e \in ac \liesin P$

\iind and hence by (1) $e \in l$.

\ind This shows that $\exists e\from Q\ \B(a,e,c) \imp
\exists e\from l\ \B(a,e,c)$. (3)

\ind Suppose $\exists f\from Q\ \B(c,f,b)$.

\iind Choose a point $f\from Q$ such that $\B(c,f,b)$.

\iind Axioms~2.1 and 2.2 then give $c \apart b$ and $f \in cb \liesin P$

\iind and hence by (1) $f \in l$.

\ind This shows that $\exists f\from Q\ \B(c,f,b) \imp \exists f\from l\
\B(c,f,b)$. (4)

\ind By (2), (3) and (4), $\exists e\from l\ \B(a,e,c) \OR
\exists f\from l\ \B(c,f,b)$.

This shows that $\forall P\ \forall l\liesin P\ \forall a,b,c \from P\ (a,b,c
\out l \and \exists d\from l\ \B(a,d,b) \imp \exists e\from l\ \B(a,e,c) \OR
\exists f\from l\ \B(c,f,b))$. \qed }

\theorem 2.13. (2D form of axiom~2.9.)
$$ \forall l\ \forall a,b,c,d,e,f\ (\B(a,d,b) \and \B(a,e,c) \and \B(c,f,b)
\and a,b,c \out l \imp d;e;f \out l) $$

\indentedlayout{

\proof

Consider any line $l$ and any points $a,b,c,d,e,f$ such that $\B(a,d,b)$,
$\B(a,e,c)$, $\B(c,f,b)$ and $a,b,c\out l$.

\ind Choose points $g,h\from l$ such that $g \apart h$.

\ind Since $a,b,c \out l=gh$, $a,g,h$ are contralinear, as are $b,g,h$ and
$c,g,h$.

\ind So choose the planes $P_1 \equiv agh$, $P_2 \equiv bgh$ and $P_3
\equiv cgh$.

\ind We have $l\liesin P_1,P_2,P_3$.

\ind Theorem~2.7(iii) says that $\exists^\infty P\ l \liesin P$,

\ind so by theorem~0.6 choose a plane $P$ such that $l \liesin P$ and $P \apart
P_1,P_2,P_3$.

\ind By axiom~1.6 (applied to the points $a,g,h$ and the planes $P_1$ and
$P$), $a;g;h \out P$,

\ind but $g,h \in l \liesin P$, so $a \out P$.

\ind Similarly $b,c \out P$.

\ind So applying axiom~2.9 to the plane $P$ and the points $a,b,c,d,e,f$
gives $d;e;f \out P$,

\ind and, since $l \liesin P$, $d;e;f \out l$.

This shows that $\forall l\ \forall a,b,c,d,e,f\ (\B(a,d,b) \and \B(a,e,c) \and
\B(c,f,b) \and a,b,c\out l \imp d;e;f \out l)$. \qed }

\subhead{2.4. Dividing a line, plane or space into two \ic{sides}}

\defn For any plane $P$ and any points $a,b$, we say that

\blob $a$ \i{lies on the opposite side of $P$ from $b$}, or $a \simapart_P b$,
iff $a,b \out P \and \exists c\from P\ \B(a,c,b)$;

\blob $a$ \i{lies on the same side of $P$ as $b$}, or $a \sim_P b$, iff
$a,b \out P \and \forall c\ (\B(a,c,b) \imp c \out P)$.

\theorem 2.14. For any plane $P$,

\item{(i)} $\forall a \out P\ \exists b\out P\ a \simapart_P b$

\item{(ii)} $\forall a,b,c\ (a \simapart_P b,c \imp b \sim_P c)$

\item{(iii)} $\simapart_P$ is a distinction relation on the points $\out P$,
and its negation is $\sim_P$

\item{(iv)} $\forall a,b\ (a \simapart_P b \imp \forall c \out P\ c \sim_P
a;b)$

\item{(v)} for any points $a,b \out P$, either $a \sim_P b$ or $a \simapart_P
b$

\item{(vi)} $\forall a,b\ (a \sim_P b \imp \forall c\ (\B(a,c,b) \imp c \sim_P
a,b))$

\item{(vii)} $\forall a\from P\ \forall b\out P\ \forall c\ (\B(a,b,c) \OR
\B(a,c,b) \imp b \sim_P c)$

\item{(viii)} $\forall a\out P\ \forall b\from P\ \forall c\ (\B(a,b,c)
\imp a \simapart_P c)$

\item{(ix)} $\forall a,b,c\ (\B(a,b,c) \and b \simapart_P c \imp a,b
\simapart_P c)$

\item{(x)} $\forall^\# a,c\ (c \out P \imp \exists b\ (\B(a,b,c) \and b
\sim_P c))$

\item{(xi)} $\forall^\# a,b\ (b \out P \imp \exists c\ (\B(a,b,c) \and b
\sim_P c))$

\item{(xii)} $\forall a,b,c\ (\B(a,b,c) \and a \out P \imp a \sim_P b \OR a
\simapart_P c)$.

\indentedlayout{

\proof

(i)

Consider any point $a \out P$.

\ind Choose a point $d\in P$.

\ind Thus $a \apart d$.

\ind By axiom~2.5, choose a point $b$ such that $\B(a,d,b)$.

\ind Then, by axiom~2.1 and axiom~2.2, $\apart\!(a,d,b)$ and $b \in ad$.

\ind By theorem~1.10(iv) choose a line $l\liesin P$ such that $d \out l$.

\ind Choose points $g,h \from l$ such that $g \apart h$.

\ind Then $d,g,h$ are contralinear and $a \out P = dgh$,

\ind so $a,d,g,h$ are contraplanar,

\ind so $bd = ad \skew gh$,

\ind so $b,d,g,h$ are contraplanar,

\ind so $b \out dgh=P$,

\ind so $a \simapart_P b$.

\ind Thus $\exists b\out P\ a \simapart_P b$.

This shows that $\forall a\out P\ \exists b\out P\ a \simapart_P b$.

\medbreak

(ii)

Consider any points $a,b,c$ such that $a \simapart_P b,c$.

\ind Then $a,b,c \out P$.

\ind Choose points $d,e\from P$ such that $\B(a,d,b)$ and $\B(a,e,c)$.

\ind Consider any point $f$ such that $\B(b,f,c)$.

\iind By axiom~2.9, $d;e;f \out P$,

\iind so in fact $f \out P$.

\ind This shows that $\forall f\ (\B(b,f,c) \imp f \out P)$,

\ind i.e., $b \sim_P c$.

This shows that $\forall a,b,c\ (a \simapart_P b,c \imp b \sim_P c)$,

\medbreak

(iii) There are three conditions (a)--(c) to check for a distinction relation.

(a) $\forall a,b\out P\ (a \simapart_P b \imp a \apart b)$ is given by
axiom~2.1.

(b) $\forall a,b\out P\ (a \simapart_P b \imp b \simapart_P a)$ is given by
axiom~2.3.

(c) $\forall a,b,c\out P\ (a \simapart_P c \imp a \simapart_P b \OR b
\simapart_P c)$ is given by axiom~2.8.

We also show that $\sim_P$ is the negation of $\simapart_P$.

Consider any points $a,b \out P$.

\ind Suppose $a \sim_P b$ and $a \simapart_P b$.

\iind Since $a \simapart_P b$, choose a point $c\in P$ such that $\B(a,c,b)$.

\iind Then, since $a \sim_P b$, $c \out P$,

\iind contrary to hypothesis.

\ind This shows that $a \sim_P b \imp \NOT a \simapart_P b$.

\ind Conversely, suppose $\NOT a \simapart_P b$.

\iind By part~(i) choose a point $c\out P$ such that $a \simapart_P c$.

\iind Then by axiom~2.8 $a \simapart_P b \OR b \simapart_P c$,

\iind so in fact $b \simapart_P c$,

\iind so by (ii) $a \sim_P b$.

\ind This shows that $\NOT a \simapart_P b \imp a \sim_P b$.

This shows that $\forall a,b\out P\ (\NOT a \simapart_P b \iff a \sim_P b)$.

\medbreak

(iv)

Consider any points $a,b$ such that $a \simapart_P b$.

\ind Then $a,b \out P$.

\ind Consider any point $c \out P$.

\iind By part~(iii), $a \simapart_P c \OR c \simapart_P b$.

\iind By part~(ii), $a \simapart_P c \imp c \sim_P b$.

\iind By part~(ii), $c \simapart_P b \imp c \sim_P a$.

\iind Thus $c \sim_P a;b$.

\ind This shows that $\forall c \out P\ c \sim_P a;b$.

This shows that $\forall a,b\ (a \simapart_P b \imp \forall c \out P\ c \sim_P
a;b)$.

\medbreak

(v)

Consider any points $a,b\out P$.

\ind By part~(i) choose a point $c \out P$ such that $a \simapart_P c$.

\ind Then by part~(iii) $a \simapart_P b \OR b \simapart_P c$.

\ind If $b \simapart_P c$ then by part~(ii) $a \sim_P b$.

\ind Hence $a \sim_P b \OR a \simapart_P b$.

\ind But by part~(iii) $\NOT(a \sim_P b \AND a \simapart_P b)$.

This shows that, for any $a,b\out P$, either $a \sim_P b$ or $a \simapart_P b$.

\medbreak

(vi)

Consider any points $a,b$ such that $a \sim_P b$.

\ind Then $a,b \out P$.

\ind Consider any point $c$ such that $\B(a,c,b)$.

\iind Then, since $a \sim_P b$, $c \out P$.

\iind Consider any point $d$ such that $\B(a,d,c)$.

\iiind Then by $\B(a,c,b)$ we have $\B_4(a,d,c,b)$, so $\B(a,d,b)$,

\iiind and so, since $a \sim_P b$, $d \out P$.

\iind This shows that $\forall d\ (\B(a,d,c) \imp d \out P)$,

\iind so $a \sim_P c$,

\iind and hence by part~(iii) $b \sim_P c$.

\ind This shows that $\forall c\ (\B(a,c,b) \imp c \sim_P a,b)$.

This shows that $\forall a,b \out P\ (a \sim_P b \imp \forall c\ (\B(a,c,b) \imp
c \sim_P a,b))$.

\medbreak

(vii)

Consider any points $a\from P$ and $b\out P$, and any point $c$ such that
$\B(a,b,c) \OR \B(a,c,b)$.

\ind Then $a \apart b,c$.

\ind Choose a line $l \equiv ab$.

\ind Since $b \in l$ but $b \out P$ we have $l \liesout P$,

\ind so, since $a \in l,P$, this gives $P \meets_a l$,

\ind hence, since $c \in l$ but $c \apart a$, we have $c \out P$.

\ind Consider any point $d$ such that $\B(b,d,c)$.

\iind Suppose $\B(a,b,c)$.

\iiind From $\B(a,b,c)$ and $\B(b,d,c)$, we have $\B_4(a,b,d,c)$, so
$\B(a,d,c)$,

\iiind so $d \apart a$.

\iind This shows that $\B(a,b,c) \imp d \apart a$.

\iind Suppose $\B(a,c,b)$.

\iiind From $\B(a,c,b)$ and $\B(c,d,b)$, we have $\B_4(a,c,d,b)$, so
$\B(a,c,d)$,

\iiind so $d \apart a$.

\iind This shows that $\B(a,c,b) \imp d \apart a$.

\iind Thus in both cases $d \apart a$.

\iind Also, $d \in l$,

\iind so, since $P \meets_a l$, $d \out P$.

\ind This shows that $\forall d\ (\B(b,d,c) \imp d \out P)$.

\ind Hence $b \sim_P c$.

This shows that $\forall a\from P\ \forall b\out P\ \forall c\ (\B(a,b,c) \OR
\B(a,c,b) \imp b \sim_P c)$.

\medbreak

(viii)

Consider any points $a,b,c$ such that $a \out P$ and $b \in P$ and $\B(a,b,c)$.

\ind Then $ab \liesout P$,

\ind so $ab \meets_b P$,

\ind so since $c \in ab$ but $c \apart b$ this gives $c \out P$.

\ind Thus $a \simapart_P c$.

This shows that $\forall a\out P\ \forall b\from P\ \forall c\ (\B(a,b,c) \imp a
\simapart_P c)$.

\medbreak

(ix)

Consider any points $a,b,c$ such that $\B(a,b,c)$ and $b \simapart_P c$.

\ind Choose a point $d \from P$ such that $\B(b,d,c)$.

\ind Then $\B_4(a,b,d,c)$, so $\B(a,d,c)$.

\ind Moreover, since $b,c \out P$, $bc \liesout P$, so $bc \meets_d P$,

\ind and $a \in bc$ and $a \apart d$, so $a \out P$.

\ind Thus $a \simapart_P c \simapart_P b$.

This shows that $\forall a,b,c\ (\B(a,b,c) \and b \simapart_P c \imp a,b
\simapart_P c)$.

\medbreak

(x)

Consider any separate points $a,c$ such that $c \out P$.

\ind Choose a point $a'$ such that $\B(a,a',c)$.

\ind Since $c \out P$ we have $ac \liesout P$, so $a;a' \out P$.

\ind Choose a point $a''$ as $a$ or $a'$, such that $a'' \out P$.

\ind Then $a'' \in ac$ and by part~(v) $a'' \sim_P c \OR a'' \simapart_P c$.

\ind Suppose $a'' \sim_P c$.

\iind Choose a point $b \equiv a'$, giving $\B(a,b,c)$.

\iind If $a'' \equiv a$ then by part~(vi) $b \sim_P c$.

\iind If $a'' \equiv a'$ then $b \sim_P c$.

\iind Thus in both cases $\exists b\ (\B(a,b,c) \and b \sim_P c)$.

\ind This shows that $a'' \sim_P c \imp \exists b\ (\B(a,b,c) \and b \sim_P c)$.

\ind Suppose $a'' \simapart_P c$.

\iind Then choose a point $d \from P$ such that $\B(a'',d,c)$,

\iind and choose a point $b$ such that $\B(d,b,c)$.

\iind Then $\B_4(a'',d,b,c)$, so $\B(a'',b,c)$.

\iind If $a'' \equiv a$ then $\B(a,b,c)$.

\iind If $a'' \equiv a'$ then $\B_4(a,a',b,c)$, so $\B(a,b,c)$.

\iind Thus in both cases $\B(a,b,c)$.

\iind Also, since $ac \liesout P$ and $d \in ac,P$ we have $b,c \out P$,

\iind so by part~(vii) $b \sim_P c$.

\iind Thus $\exists b\ (\B(a,b,c) \and b \sim_P c)$.

\ind This shows that $a'' \simapart_P c \imp
\exists b\ (\B(a,b,c) \and b \sim_P c)$.

\ind Thus in both cases $\exists b\ (\B(a,b,c) \and b \sim_P c)$.

This shows that $\forall^\# a,c\ (c \out P \imp \exists b\ (\B(a,b,c) \and b
\sim_P c))$.

\medbreak

(xi)

Consider any separate points $a,b$ such that $b \out P$.

\ind Choose a point $d$ such that $\B(a,b,d)$.

\ind By part~(x) choose a point $c$ such that $\B(b,c,d)$ and $b \sim_P c$.

\ind Then $\B_4(a,b,c,d)$, so $\B(a,b,c)$.

\ind Thus $\exists c\ (\B(a,b,c) \and b \sim_P c)$.

This shows that $\forall^\# a,b\ (b \out P \imp \exists c\ (\B(a,b,c) \and b
\sim_P c))$.

\medbreak

(xii)

Consider any points $a,b,c$ such that $\B(a,b,c)$ and $a \out P$.

\ind Then $ab \liesout P$,

\ind so $b;c \out P$,

\ind so $a \sim_P b \OR a \simapart_P b \OR a \sim_P c \OR a \simapart_P c$.

\ind Suppose $a \simapart_P b$.

\iind Choose a point $d\from P$ such that $\B(a,d,b)$.

\iind Then $\B_4(a,d,b,c)$, so $\B(a,d,c)$,

\iind and $ab \meets_d P$,

\iind so $c \out P$,

\iind so $a \simapart_P c$.

\ind This shows that $a \simapart_P b \imp a \simapart_P c$.

\ind By part~(vi) $a \sim_P c \imp a \sim_P b$.

\ind Thus $a \sim_P b \OR a \simapart_P c$.

This shows that $\forall a,b,c\ (\B(a,b,c) \and a \out P \imp a \sim_P b \OR a
\simapart_P c)$. \qed }

\theorem 2.15.

\item{(i)} $\forall P\ \forall a,a',b\ (a \simapart_P b \imp a \apart a' \OR a'
\simapart_P b)$

\item{(ii)} $\forall P\ \forall a,a',b\ (a \sim_P b \imp a \apart a' \OR a'
\sim_P b)$

\item{(iii)} $\forall P,Q\ \forall a,b\ (a \simapart_P b \imp P \apart Q \OR a
\simapart_Q b)$

\item{(iv)} $\forall P,Q\ \forall a,b\ (a \sim_P b \imp P \apart Q \OR a
\sim_Q b)$

\indentedlayout{

\proof

(i)

Consider any plane $P$ and any points $a,a',b$ such that $a \simapart_P b$.

\ind Then $a,b \out P$,

\ind so $a \apart a' \OR a' \out P$,

\ind so $a \apart a' \OR a \simapart_P a' \OR a \sim_P a'$.~(1)

\ind We have $a \simapart_P a' \imp a \apart a'$,~(2)

\ind and $a \sim_P a' \imp a' \simapart_P b$,~(3)

\ind so by (1), (2) and (3) $a \apart a' \OR a' \simapart_P b$.

This shows that $\forall P\ \forall a,a',b\ (a \simapart_P b \imp a \apart a'
\OR a' \simapart_P b)$.

\medbreak

(ii)

Consider any plane $P$ and any points $a,a',b$ such that $a \sim_P b$.

\ind Then $b \out P$,

\ind so by theorem~2.14(i) choose a point $b^*$ such that $b \simapart_P b^*$.

\ind Then $a \simapart_P b^*$,

\ind so by part~(i) $a \apart a' \OR a' \simapart_P b^*$,

\ind so $a \apart a' \OR a' \sim_P b$.

This shows that $\forall P\ \forall a,a',b\ (a \sim_P b \imp a \apart a' \OR a'
\sim_P b)$.

\medbreak

(iii)

Consider any planes $P,Q$ and any points $a,b$ such that $a \simapart_P b$.

\ind Then $a,b \out P$.

\ind Choose a point $c \from P$ such that $\B(a,c,b)$.

\ind We have $a \out Q \OR Q \apart P$ and $b \out Q \OR Q \apart P$.~(1)

\ind Suppose $a,b \out Q$.

\iind Then $a \sim_Q b \OR a \simapart_Q b$.~(2)

\iind Suppose $a \sim_Q b$.

\iiind Then, by definition of $\sim_Q$, $c \out Q$,

\iiind and since $c \in P$ this implies $P \apart Q$.

\iind This shows that $a \sim_Q b \imp P \apart Q$.~(3)

\iind By (2) and (3), $P \apart Q \OR a \simapart_Q b$.

\ind This shows that $a,b \out Q \imp P \apart Q \OR a \simapart_Q b$.~(4)

\ind By (1) and (4), $P \apart Q \OR a \simapart_Q b$.

This shows that $\forall P,Q\ \forall a,b\ (a \simapart_P b \imp P \apart Q \OR
a \simapart_Q b)$.

\medbreak

(iv)

Consider any planes $P,Q$ and any points $a,b$ such that $a \sim_P b$.

\ind Then $a,b \out P$,

\ind so $P \apart Q \OR a \out Q$ and $P \apart Q \OR b \out Q$.~(5)

\ind Suppose $a,b \out Q$.

\iind Then $a \sim_Q b \OR a \simapart_Q b$.

\iind By part~(iii) $a \simapart_Q b \imp P \apart Q \OR a \simapart_P b$.

\iind So, since $a \sim_P b$, this all gives $P \apart Q \OR a \sim_Q b$.

\ind This shows that $a,b \out Q \imp P \apart Q \OR a \sim_Q b$.~(6)

\ind By (5) and (6), $P \apart Q \OR a \sim_Q b$.

This shows that $\forall P,Q\ \forall a,b\ (a \sim_P b \imp P \apart Q \OR a
\sim_Q b)$. \qed }

\defn Given a plane $P$ and a line $l\liesin P$, for any point $a$ we shall
write $a \in P\sm l$ to mean $a \in P \AND a \out l$.

\defn Given a plane $P$ and a line $l\liesin P$, for any points $a,b$, we say
that

\blob $a$ \i{lies on the opposite side of $l$ from $b$ (in $P$)}, or $a
\simapart_{lP} b$, iff $a,b \in P\sm l \and \exists c\from l\ \B(a,c,b)$;

\blob $a$ \i{lies on the same side of $l$ as $b$ (in $P$)}, or $a \sim_{lP} b$,
iff $a,b \in P\sm l \and \forall c\ (\B(a,c,b) \imp c \out l)$.

\theorem 2.16. For any plane $P$ and line $l\liesin P$,

\item{(i)} there exists a plane $Q$ such that $P \meets_l Q$,

\item{(ii)} for any plane $Q$ such that $P \meets_l Q$,
$$ \forall a,b\from P\ \ ((a \sim_{lP} b \iff a \sim_Q b) \ \and \
(a \simapart_{lP} b \iff a \simapart_Q b)). $$

\indentedlayout{

\proof

(i) merely restates theorem~1.19(ii).

\smallskip

(ii)

Consider any plane $Q$ such that $P \meets_l Q$.

\ind Consider any points $a,b \from P$.

\iind Then $a \out l \iff a \out Q$ and $b \out l \iff b \out Q$.

\iind Consider any point $c$ such that $\B(a,c,b)$.

\iiind Then $a \apart b$,

\iiind so $c \in ab \liesin P$,

\iiind so $c \out l \iff c \out Q$,

\iiind so $c \in l \iff c \in Q$.

\iind This shows that $\forall c\ (\B(a,c,b) \imp (c \out l \iff c \out Q))$
and $\forall c\ (\B(a,c,b) \imp (c \in l \iff c \in Q))$.

\iind Then $a \sim_{lP} b$ iff $a,b \out l \and \forall c\ (B(a,c,b) \imp c
\out l)$

\iind iff $a,b \out Q \and \forall c\ (B(a,c,b) \imp c \out Q)$ iff $a \sim_Q
b$.

\iind Then $a \simapart_{lP} b$ iff $a,b \out l \and \exists c\from l\
B(a,c,b)$

\iind iff $a,b \out Q \and \exists c\from Q\ B(a,c,b)$
iff $a \simapart_Q b$.

\ind This shows that $\forall a,b\from P\ ((a \sim_{lP} b \iff a \sim_Q b) \and
(a \simapart_{lP} b \iff a \simapart_Q b))$.

This proves part~(ii). \qed }

\theorem 2.17. For any plane $P$ and any line $l\liesin P$,

\item{(i)} $\forall a\from P\sm l\ \exists b\from P\sm l\ a
\simapart_{lP} b$,

\item{(ii)} $\forall a,b,c\from P\ (a \simapart_{lP} b,c \imp b
\sim_{lP} c)$,

\item{(iii)} $\simapart_{lP}$ is a distinction relation on the points $\in P\sm
l$, and its negation is $\sim_{lP}$,

\item{(iv)} $\forall a,b\ (a \simapart_{lP} b \imp \forall c\from P\sm l\ c
\sim_{lP} a;b)$,

\item{(v)} for any points $a,b\from P\sm l$, either $a \sim_{lP} b$ or
$a \simapart_{lP} b$,

\item{(vi)} $\forall a,b\ (a \sim_{lP} b \imp \forall c\ (\B(a,c,b) \imp c
\sim_{lP} a,b))$,

\item{(vii)} $\forall a\from l\ \forall b\from P\sm l\ \forall c\
(\B(a,b,c) \OR \B(a,c,b) \imp b \sim_{lP} c)$,

\item{(viii)} $\forall a\from P\sm l\ \forall b\from l\ \forall c\ (\B(a,b,c)
\imp a \simapart_{lP} c)$,

\item{(ix)} $\forall a,b,c\ (\B(a,b,c) \and b \simapart_{lP} c \imp a,b
\simapart_{lP} c)$,

\item{(x)} $\forall^\# a,c\from P\ (c \out l \imp \exists b\ (\B(a,b,c) \and b
\sim_{lP} c))$,

\item{(xi)} $\forall^\# a,b\from P\ (b \out l \imp \exists c\ (\B(a,b,c) \and b
\sim_{lP} c))$,

\item{(xii)} $\forall a,b,c\from P\ (\B(a,b,c) \and a \out l \imp a \sim_{lP} b
\OR a \simapart_{lP} c)$,

\item{(xiii)} $\forall m \liesin P\ \forall a\ (l \meets_a m \imp
\forall b,c\from m\ (b \simapart_{lP} c \iff \B(b,a,c)))$.

\indentedlayout{

\proof

By theorem~2.16(i) choose a plane $Q$ such that $P \meets_l Q$.

(i)

Consider any point $a\from P\sm l$.

\ind Choose a point $c\in l \liesin P$.

\ind By axiom~2.5 choose a point $b$ such that $\B(a,c,b)$.

\ind Then, by axiom~2.1 and axiom~2.2, $\apart\!(a,c,b)$ and $b \in ac$.

\ind Since $a,c \in P$, $ac \liesin P$, so $b \in P$.

\ind Since $a \in ac$ and $a\out l$, $ac \apart l$, so $ac \meets_c l$,

\ind so, since $b \in ac$ but $b \apart c$, this gives $b \out l$.

\ind Thus $b \in P \sm l$,

\ind and hence $a \simapart_{lP} b$.

This shows that $\forall a\from P\sm l\ \exists b\from P\sm l\ a \simapart_{lP}
b$.

\medbreak

(ii--xii)

We have $\forall a\from l\ a \in Q$ and $\forall a\from P\sm l\ a \out Q$.

Parts~(ii--xii) then follow from theorem~2.14 using theorem~2.16(ii). I shall
just give the argument for part~(vii).

Consider any points $a,b,c$ such that $a\from l$ and $b\from P\sm l$ and
$\B(a,b,c) \OR \B(a,c,b)$.

\ind Then $a,b \in P$, so $c \in ab \liesin P$.

\ind Now $a \in Q$ and $b \out Q$,

\ind so by theorem~2.14(vii) $b \sim_Q c$.

\ind so by theorem~2.16(ii) $b \sim_{lP} c$.

This shows that $\forall a\from l\ \forall b\from P\sm l\ \forall c\ (\B(a,b,c)
\OR \B(a,c,b) \imp b \sim_{lP} c)$.

\medbreak

(xiii)

Consider any line $m \liesin P$ and any point $a$ such that $l \meets_a m$, and
any points $b,c\from m$.

\ind Suppose $b \simapart_{lP} c$.

\iind Choose a point $a' \from l$ such that $\B(b,a',c)$.

\iind Then $m=bc$, and $a' \in l,m$,

\iind so $a'=a$,

\iind so by theorem~2.1(iv) $\B(b,a,c)$.

\ind This shows that $b \simapart_{lP} c \imp \B(b,a,c)$.

\ind Suppose $\B(b,a,c)$.

\iind Then $b,c \apart a$, so $b,c \out l$,

\iind but $b,c \in m \liesin P$,

\iind so $b \simapart_{lP} c$.

\ind This shows that $\B(b,a,c) \imp b \simapart_{lP} c$.

This shows that $\forall m \liesin P\ \forall a\ (l \meets_a m \imp \forall
b,c\from m\ (b \simapart_{lP} c \iff \B(b,a,c)))$. \qed }

\theorem 2.18.

\item{(i)} $\forall P\ \forall l\liesin P\ \forall a,a',b\from P\ (a
\simapart_{lP} b \imp a \apart a' \OR a' \simapart_{lP} b)$

\item{(ii)} $\forall P\ \forall l\liesin P\ \forall a,a',b\from P\ (a
\sim_{lP} b \imp a \apart a' \OR a' \sim_{lP} b)$

\item{(iii)} $\forall P\ \forall l,m \liesin P\ \forall a,b\ (a \simapart_{lP}
b \imp l \apart m \OR a \simapart_{mP} b)$

\item{(iv)} $\forall P\ \forall l,m \liesin P\ \forall a,b\ (a \sim_{lP}
b \imp l \apart m \OR a \sim_{mP} b)$

\indentedlayout{

\proof

(i)

Consider any plane $P$ and any line $l\liesin P$ and any points $a,a',b\from P$
such that $a \simapart_{lP} b$.

\ind By theorem~2.16(i) choose a plane $Q$ such that $P \meets_l Q$.

\ind By theorem~2.16(ii) $a \simapart_Q b$,

\ind so by theorem~2.15(i) $a \apart a' \OR a' \simapart_Q b$,

\ind so by theorem~2.16(ii) $a \apart a' \OR a' \simapart_{lP} b$.

This shows that $\forall P\ \forall l\liesin P\ \forall a,a',b\from P\ (a
\simapart_{lP} b \imp a \apart a' \OR a' \simapart_{lP} b)$.

\medbreak

(ii)

Consider any plane $P$ and any line $l\liesin P$ and any points $a,a',b\from P$
such that $a \sim_{lP} b$.

\ind By theorem~2.16(i) choose a plane $Q$ such that $P \meets_l Q$.

\ind By theorem~2.16(ii) $a \sim_Q b$,

\ind so by theorem~2.15(ii) $a \apart a' \OR a' \sim_Q b$,

\ind so by theorem~2.16(ii) $a \apart a' \OR a' \sim_{lP} b$.

This shows that $\forall P\ \forall l\liesin P\ \forall a,a',b\from P\ (a
\sim_{lP} b \imp a \apart a' \OR a' \sim_{lP} b)$.

\medbreak

(iii)

Consider any plane $P$, any lines $l,m \liesin P$, and any points $a,b$ such
that $a \simapart_{lP} b$.

\ind Then $a,b \in P\sm l$.

\ind Choose a point $c\from l$ such that $\B(a,c,b)$.

\ind Then $a \out m \OR l \apart m$ and $b \out m \OR l \apart m$.~(1)

\ind Suppose $a,b \out m$.

\iind Then $a \sim_{mP} b \OR a \simapart_{mP} b$.~(2)

\iind Suppose $a \sim_{mP} b$.

\iiind Then, by definition of $\sim_{mP}$, $c \out m$,

\iiind and since $c \in l$ this implies $l \apart m$.

\iind This shows that $a \sim_{mP} b \imp l \apart m$.~(3)

\iind By (2) and (3), $l \apart m \OR a \simapart_{mP} b$.

\ind This shows that $a,b \out m \imp l \apart m \OR a \simapart_{mP} b$.~(4)

\ind By (1) and (4), $l \apart m \OR a \simapart_{mP} b$.

This shows that $\forall P\ \forall l,m \liesin P\ \forall a,b\ (a
\simapart_{lP} b \imp l \apart m \OR a \simapart_{mP} b)$.

\medbreak

(iv)

Consider any plane $P$, any lines $l,m \liesin P$, and any points $a,b$ such
that $a \sim_{lP} b$.

\ind Then $b \in P\sm l$,

\ind so by theorem~2.17(i) choose a point $b^*$ such that $b \simapart_{lP}
b^*$,

\ind giving $a \simapart_{lP} b^*$,

\ind so by part~(iii) $l \apart m \OR a \simapart_{mP} b^*$.

\ind Also, from $b \simapart_{lP} b^*$, part~(iii) gives $l \apart m \OR b
\simapart_{mP} b^*$.

\ind If $a \simapart_{mP} b^*$ and $b \simapart_{mP} b^*$ then $a \sim_{mP} b$.

\ind Hence $l \apart m \OR a \sim_{mP} b$.

This shows that $\forall P\ \forall l,m \liesin P\ \forall a,b\ (a \sim_{lP} b
\imp l \apart m \OR a \sim_{mP} b)$. \qed }

\defn Given a line $l$ and a point $a\in l$, for any point $b$ we shall write
$b \in l\sm a$ to mean $b \in l \AND b \apart a$.

\defn Given a line $l$ and a point $a\in l$, for any points $b,c$, we say that

\blob $b$ \i{lies on the opposite side of} $a$ \i{from} $c$ (\i{on} $l$),
or $b \simapart_{al} c$, iff $b,c \in l\sm a \and \B(b,a,c)$;

\blob $b$ \i{lies on the same side of} $a$ \i{as} $c$ (\i{on} $l$), or
$b \sim_{al} c$, iff $b,c \in l\sm a \and \NOT\B(b,a,c)$.

\theorem 2.19. For any plane $l$ and point $a\in l$,

\item{(i)} there exists a plane $P$ such that $P \meets_a l$,

\item{(ii)} for any plane $P$ such that $P \meets_a l$,
$$ \forall b,c\from l\ \ ((b \sim_{al} c \iff b \sim_P c) \ \and \
(b \simapart_{al} c \iff b \simapart_P c)). $$

\indentedlayout{

\proof (i) merely restates theorem~1.19(i).

\smallskip

(ii)

Consider any plane $P$ such that $P \meets_a l$.

\ind Consider any points $b,c\from l$.

\iind Then $b \apart a \iff b \out P$ and $c \apart a \iff c \out P$.

\iind Suppose $b \simapart_{al} c$.

\iiind Then $b,c \apart a$ and $\B(b,a,c)$,

\iiind so $b,c \out P$,

\iiind so $b \simapart_P c$.

\iind This shows that $b \simapart_{al} c \imp b \simapart_P c$.

\iind Conversely, suppose $b \simapart_P c$.

\iiind Choose $d\from P$ such that $\B(b,d,c)$.

\iiind Then $b \apart c$ and $d \in bc = l$,

\iiind so, by $P \meets_a l$, we have $d=a$,

\iiind so $\B(b,a,c)$,

\iiind so $b,c \apart a$,

\iiind so $b \simapart_{al} c$.

\iind This shows that $b \simapart_P c \imp b \simapart_{al} c$.

\iind Thus $b \simapart_{al} c \iff b \simapart_P c$.

\iind Hence $b \sim_{al} c \iff b \sim_P c$.

\ind This shows that $\forall b,c\from l\ ((b \sim_{al} c \iff b \sim_P c) \and
(b \simapart_{al} c \iff b \simapart_P c))$.

This proves part~(ii). \qed

}

\theorem 2.20. For any line $l$ and point $a\in l$,

\item{(i)} $\forall b\from l\sm a\ \exists c\from l\sm a\
b \simapart_{al} c$,

\item{(ii)} $\forall b,c,d\ (b \simapart_{al} c,d \imp c \sim_{al} d)$,

\item{(iii)} $\simapart_{al}$ is a distinction relation on the points
$\in l\sm a$, and $\sim_{al}$ is its negation,

\item{(iv)} $\forall b,c\ (b \simapart_{al} c \imp
\forall d\from l\sm a\ d \sim_{al} b;c)$,

\item{(v)} for any points $b,c\from l\sm a$, either $b \sim_{al} c$ or
$b \simapart_{al} c$,

\item{(vi)} $\forall b,c\ (b \sim_{al} c \imp \forall d\ (\B(b,d,c) \imp d
\sim_{al} b,c))$,

\item{(vii)} $\forall b\from l\ \forall c\ (\B(a,b,c)\OR \B(a,c,b) \imp
b \sim_{al} c)$,

\item{(viii)} $\forall b\from l\ \forall c\ (\B(b,a,c) \imp b \simapart_{al}
c)$,

\item{(ix)} $\forall b,c,d\ (\B(b,c,d) \and c \simapart_{al} d \imp b,c
\simapart_{al} d)$,

\item{(x)} $\forall^\# b,d\from l\ (d \apart a \imp \exists c\ (\B(b,c,d) \and c
\sim_{al} d))$,

\item{(xi)} $\forall^\# b,c\from l\ (c \apart a \imp \exists d\ (\B(b,c,d) \and
c \sim_{al} d))$,

\item{(xii)} $\forall b,c,d\from l\ (\B(b,c,d) \and b \apart a \imp b \sim_{al}
c \OR b \simapart_{al} d)$.

\indentedlayout{

\proof

By theorem~2.19(i), choose a plane $P$ such that $P \meets_a l$.

(i)

Consider any point $b\from l\sm a$.

\ind By axiom~2.5 choose a point $c$ such that $\B(b,a,c)$.

\ind By axioms~2.1 and 2.2, $\apart\!(b,a,c)$ and $c \in l$,

\ind so $c \in l\sm a$,

\ind so $b \simapart_{al} c$.

This shows that $\forall b\from l\sm a\ \exists c\from l\sm a\ b \simapart_{al}
c$.

\medbreak

(ii--xii)

We have $a \in P$ and $\forall b\from l\sm a\ b \out P$.

Parts~(ii--xii) then follow from theorem~2.14 using theorem~2.19(ii). I shall
just give the argument for part~(vii).

Consider any point $b\from l$ and any point $c$ such that $\B(a,c,b)\OR
\B(a,b,c)$.

\ind Then $a \apart b,c$ and $c \in ab = l$ and $b \out P$,

\ind so by theorem~2.14(vii) $b \sim_P c$,

\ind so by theorem~2.19(ii) $b \sim_{al} c$.

This shows that $\forall b\from l\ \forall c\ (\B(a,b,c)\OR \B(a,c,b) \imp b
\sim_{al} c)$. \qed }

\theorem 2.21.

\item{(i)} $\forall l\ \forall a,b,b',c\from l\ (b \simapart_{al} c \imp b
\apart b' \OR b' \simapart_{al} c)$

\item{(ii)} $\forall l\ \forall a,b,b',c\from l\ (b \sim_{al} c \imp b
\apart b' \OR b' \sim_{al} c)$

\item{(iii)} $\forall l\ \forall a,a'\from l\ \forall b,c\ (b \simapart_{al} c
\imp a \apart a' \OR b \simapart_{a'l} c)$

\item{(iv)} $\forall l\ \forall a,a'\from l\ \forall b,c\ (b \sim_{al} c \imp a
\apart a' \OR b \sim_{a'l} c)$

\indentedlayout{

\proof

(i)

Consider any line $l$ and any points $a,b,b',c\from l$ such that $b
\simapart_{al} c$.

\ind Then $\B(b,a,c)$,

\ind so by theorem~2.1(ii) $b \apart b' \OR \B(b',a,c)$,

\ind so $b \apart b' \OR b' \simapart_{al} c$.

This shows that $\forall l\ \forall a,b,b',c\from l\ (b \simapart_{al} c \imp b
\apart b' \OR b' \simapart_{al} c)$.

\medbreak

(ii)

Consider any line $l$ and any points $a,b,b',c\from l$ such that $b \sim_{al}
c$.

\ind By theorem~2.19(i) choose a plane $P$ such that $P \meets_a l$.

\ind By theorem~2.19(ii) $b \sim_P c$,

\ind so by theorem~2.15(ii) $b \apart b' \OR b' \sim_P c$,

\ind so by theorem~2.19(ii) $b \apart b' \OR b' \sim_{al} c$.

This shows that $\forall l\ \forall a,b,b',c\from l\ (b \sim_{al} c \imp b
\apart b' \OR b' \sim_{al} c)$.

\medbreak

(iii)

Consider any line $l$, any points $a,a'\from l$, and any points $b,c$, such that
$b \simapart_{al} c$.

\ind Then $b,c \in l$ and $\B(b,a,c)$,

\ind so by theorem~2.1(iii) $a \apart a' \OR \B(b,a',c)$,

\ind so $a \apart a' \OR b \simapart_{a'l} c$.

This shows that $\forall l\ \forall a,a'\from l\ \forall b,c\ (b \simapart_{al}
c \imp a \apart a' \OR b \simapart_{a'l} c)$.

\medbreak

(iv)

Consider any line $l$, any points $a,a'\from l$, and any points $b,c$, such that
$b \sim_{al} c$.

\ind Then $c \in l\sm a$,

\ind so by theorem~2.20(i) choose a point $c^*$ such that $c \simapart_{al}
c^*$,

\ind giving $b \simapart_{al} c^*$,

\ind so by part~(iii) $a \apart a' \OR b \simapart_{a'l} c^*$.

\ind Also, from $c \simapart_{al} c^*$, part~(iii) gives $a \apart a' \OR c
\simapart_{a'l} c^*$.

\ind If $b \simapart_{a'l} c^*$ and $c \simapart_{a'l} c^*$ then $b \sim_{a'l}
c$.

\ind Hence $a \apart a' \OR b \sim_{a'l} c$.

This shows that $\forall l\ \forall a,a'\from l\ \forall b,c\ (b \sim_{al} c
\imp a \apart a' \OR b \sim_{a'l} c)$. \qed }

\theorem 2.22.

\item{(i)} $\forall l\ \forall a,b\from l\ \exists c,d \from l\ (\B(a,c,d)
\and \B(b,c,d))$

\item{(ii)} $\forall l\ \forall a,b\from l\ \exists c \from l\ a \sim_{cl} b$

\item{(iii)} $\forall P\ \forall a,b\from P\ \exists l\liesin P\ a \sim_{lP} b$

\indentedlayout{

\proof

(i)

Consider any line $l$ and any points $a,b\from l$.

\ind By theorem~1.4(i) choose a point $e\from l$ such that $e \apart a$.

\ind Choose points $f,g$ such that $\B(f,e,a)$ and $\B(e,a,g)$.

\ind Choose a point $h$ such that $\B(a,g,h)$.

\ind Note that $f,g,h \in l$.

\ind We have $\B_4(f,e,a,g)$ and $\B_4(e,a,g,h)$, so $\B(f,e,g)$ and
$\B(e,g,h)$,

\ind so by theorem~2.1(vi) $\B(f,e,b) \OR \B(b,g,h)$. (1)

\ind Suppose $\B(f,e,b)$.

\iind Taking $c$ as $e$ and $d$ as $f$ gives $\exists c,d\from l\ (\B(a,c,d)
\and \B(b,c,d))$.

\ind This shows that $\B(f,e,b) \imp \exists c,d\from l\ (\B(a,c,d) \and
\B(b,c,d))$. (2)

\ind Suppose $\B(b,g,h)$.

\iind Taking $c$ as $g$ and $d$ as $h$ gives $\exists c,d\from l\ (\B(a,c,d)
\and \B(b,c,d))$.

\ind This shows that $\B(b,g,h) \imp \exists c,d\from l\ (\B(a,c,d) \and
\B(b,c,d))$. (3)

\ind By (1), (2) and (3), $\exists c,d\from l\ (\B(a,c,d) \and
\B(b,c,d))$.

This shows that $\forall l\ \forall a,b\from l\ \exists c,d \from l\ (\B(a,c,d)
\and \B(b,c,d))$.

\medbreak

(ii)

Consider any line $l$ and any points $a,b\from l$.

\ind By part (i), choose points $c,d\from l$ such that $\B(a,c,d)$ and
$\B(b,c,d)$.

\ind Then $a \simapart_{cl} d \simapart_{cl} b$,

\ind so $a \sim_{cl} b$.

This shows that $\forall l\ \forall a,b\from l\ \exists c \from l\ a \sim_{cl}
b$.

\medbreak

(iii)

Consider any plane $P$ and any points $a,b\from P$.

\ind Theorem~2.7(iv) says that $\exists^\infty e\ e \in P$, so choose a point
$e\from P$ such that $e \apart a,b$.

\ind Theorem~2.7(v) says that $\exists^\infty l\ (e \in l \and l\liesin P)$, so
choose $l\apart ea,eb$ such that $e \in l$ and $l\liesin P$.

\ind Then $l \meets_e ea$ and $l \meets_e eb$,

\ind so $a,b \out l$,

\ind so by theorem~2.17(v) $a \sim_{lP} b \OR a \simapart_{lP} b$. (1)

\ind If $a \sim_{lP} b$ then $\exists l\liesin P\ a \sim_{lP} b$. (2)

\ind Suppose $a \simapart_{lP} b$.

\iind Then $a \apart b$,

\iind so choose a line $m$ as $ab \liesin P$.

\iind Choose a point $c$ such that $\B(c,a,b)$.

\iind Then $c \in m \liesin P$.

\iind Theorem~2.7(v) says that $\exists^\infty n\ (c \in n \and n \liesin P)$,

\iind so choose $n\apart m$ such that $c \in n$ and $n \liesin P$.

\iind Thus $n \meets_c m$.

\iind Now, $a,b \apart c$ and $a,b \in m$, so $a,b \out n$.

\iind Consider any point $d$ such that $\B(a,d,b)$.

\iiind Then by $\B(c,a,b)$ we have $\B_4(c,a,d,b)$, so $\B(c,a,d)$,

\iiind so $d \apart c$,

\iiind and $d \in m$, so $d \out n$.

\iind This shows that $\forall d\ (\B(a,d,b) \imp d \out n)$,

\iind so $a \sim_{nP} b$

\iind so $\exists l\liesin P\ a \sim_{lP} b$.

\ind This shows that $a \simapart_{lP} b \imp \exists l\liesin P\ a \sim_{lP}
b$. (3)

\ind By (1), (2) and (3), $\exists l\liesin P\ a \sim_{lP} b$.

This shows that $\forall P\ \forall a,b\from P\ \exists l\liesin P\ a \sim_{lP}
b$. \qed }

\defn For any point $a,b,c$, define $b \sim_a c$ by the following equivalent
conditions:

\item{(a)} $\exists l\ (a \in l \and b \sim_{al} c)$

\item{(b)} $\exists d\ (\B(d,a,b) \and \B(d,a,c))$

\item{(c)} $\exists e\ (\B(a,b,e) \and \B(a,c,e))$

\item{(d)} $\exists f\ (\B(a,f,b) \and \B(a,f,c))$

\theorem 2.23.

\item{(i)} The four conditions in the definition of $b \sim_a c$ are equivalent.

\item{(ii)} For any point $a$, $\sim_a$ is an equivalence relation on the
points apart from $a$.

\item{(iii)} $\forall a,b,c\ (\B(a,b,c) \imp b \sim_a c)$

\item{(iv)} $\forall a,b,c\ (b \sim_a c \imp \NOT\B(b,a,c))$

\item{(v)} $\forall P\ \forall l\ \forall a\ (P \meets_a l \imp \forall
b,c\from l\ (b \sim_a c \iff b \sim_P c))$

\item{(vi)} $\forall P\ \forall^\# l,m\liesin P\ \forall a\from l,m\
\forall b,c\from m\ (b \sim_a c \iff b \sim_{lP} c)$

\item{(vii)} $\forall P\ \forall l\liesin P\ \forall a\from l\ \forall b,c\from
P\ (b \sim_a c \and b \out l \imp b \sim_{lP} c)$

\item{(viii)} $\forall a,b,c,d\ (\B(a,c,b) \and c \sim_a d \and c \sim_b d
\imp \B(a,d,b))$

\item{(ix)} $\forall^\#a,b\ \forall c\from ab\ (c \sim_a b \OR c \sim_b a)$

\item{(x)} $\forall a,b,c\ (c \sim_a b \and c \sim_b a \iff \B(a,c,b))$

\item{(xi)} $\forall a,b,c\ (b \sim_a c \imp (b \apart c \iff \B(a,b,c) \OR
\B(a,c,b)))$

\indentedlayout{

\proof

(i)

Consider any points $a,b,c$.

\ind \under{(a)$\imp$(b)}

\ind Suppose $\exists l\ (a \in l \and b \sim_{al} c)$.

\iind Choose such a line $l$.

\iind Then $b,c \in l\sm a$ and $\NOT\B(b,a,c)$.

\iind Choose a point $d$ such that $\B(d,a,b)$.

\iind Then $d \in l$ and $d \apart a$,

\iind so $d \simapart_{al} b \sim_{al} c$,

\iind so $\B(d,a,c)$.

\iind Thus $\exists d\ (\B(d,a,b) \and \B(d,a,c))$.

\ind This shows that $\exists l\ (a \in l \and b \sim_{al} c) \imp \exists d\
(\B(d,a,b) \and \B(d,a,c))$.

\ind \under{(b)$\imp$(c)}

\ind Suppose $\exists d\ (\B(d,a,b) \and \B(d,a,c))$.

\iind Choose such a point $d$.

\iind Choose a point $e_1$ such that $\B(a,b,e_1)$.

\iind Then $a,b,d,c,e_1 \in ab$,

\iind and by $\B(d,a,b)$ we have $\B_4(d,a,b,e_1)$, so $\B(d,a,e_1)$.

\iind Since $e_1 \apart b$, we have $e_1 \apart c \OR c \apart b$.~(1)

\iind Suppose $e_1 \apart c$.

\iiind Then $\apart\!(a,e_1,c)$,

\iiind so by axiom~2.6 $\B(c,a,e_1) \OR \B(a,c,e_1) \OR \B(a,e_1,c)$.~(2)

\iiind But, from $\B(d,a,c)$ and $\B(d,a,e_1)$, theorem~2.1(ix) gives
$\NOT\B(c,a,e_1)$.~(3)

\iiind Suppose $\B(a,c,e_1)$.

\iiiind Then, taking $e$ as $e_1$, we have $\exists e\ (\B(a,b,e) \and
\B(a,c,e))$.

\iiind This shows that $\B(a,c,e_1) \imp \exists e\ (\B(a,b,e) \and
\B(a,c,e))$.~(4)

\iiind Suppose $\B(a,e_1,c)$.

\iiiind Choose a point $e$ such that $\B(e_1,c,e)$.

\iiiind Then $\B_4(a,e_1,c,e)$, so $\B(a,c,e)$.

\iiiind Also $\B(a,b,e_1)$ and $\B(a,e_1,c)$ give $\B_4(a,b,e_1,c)$,
so $\B(a,b,c)$.

\iiiind So $\B_4(a,b,c,e)$, so $\B(a,b,e)$.

\iiiind Thus $\exists e\ (\B(a,b,e) \and \B(a,c,e))$.

\iiind This shows that $\B(a,e_1,c) \imp \exists e\ (\B(a,b,e) \and
\B(a,c,e))$.~(5)

\iiind From (2), (3), (4) and (5), $\exists e\ (\B(a,b,e) \and \B(a,c,e))$.

\iind This shows that $e_1 \apart c \imp \exists e\ (\B(a,b,e) \and
\B(a,c,e))$.~(6)

\iind Suppose $c \apart b$.

\iiind Then $\apart\!(a,b,c)$,

\iiind So by axiom~2.6 $\B(c,a,b) \OR \B(a,c,b) \OR \B(a,b,c)$.~(7)

\iiind But, from $\B(d,a,b)$ and $\B(d,a,c)$, theorem~2.1(ix) gives
$\NOT\B(c,a,b)$.~(8)

\iiind Suppose $\B(a,c,b)$.

\iiiind Choose a point $e$ such that $\B(c,b,e)$.

\iiiind Then $\B_4(a,c,b,e)$, so $\B(a,b,e)$ and $\B(a,c,e)$.

\iiiind Thus $\exists e\ (\B(a,b,e) \and \B(a,c,e))$.

\iiind This shows that $\B(a,c,b) \imp \exists e\ (\B(a,b,e) \and
\B(a,c,e))$.~(9)

\iiind Suppose $\B(a,b,c)$.

\iiiind Choose a point $e$ such that $\B(b,c,e)$.

\iiiind Then $\B_4(a,b,c,e)$, so $\B(a,b,e)$ and $\B(a,c,e)$.

\iiiind Thus $\exists e\ (\B(a,b,e) \and \B(a,c,e))$.

\iiind This shows that $\B(a,b,c) \imp \exists e\ (\B(a,b,e) \and
\B(a,c,e))$.~(10)

\iiind From (7), (8), (9) and (10), $\exists e\ (\B(a,b,e) \and \B(a,c,e))$.

\iind This shows that $c \apart b \imp \exists e\ (\B(a,b,e) \and
\B(a,c,e))$.~(11)

\iind From (1), (6) and (11), $\exists e\ (\B(a,b,e) \and \B(a,c,e))$.

\ind This shows that $\exists d\ (\B(d,a,b) \and \B(d,a,c)) \imp
\exists e\ (\B(a,b,e) \and \B(a,c,e))$.

\ind \under{(c)$\imp$(d)}

\ind Suppose $\exists e\ (\B(a,b,e) \and \B(a,c,e))$.

\iind Choose such a point $e$.

\iind Choose a point $f_1$ such that $\B(a,f_1,b)$.

\iind Then $a,b,e,c,f_1 \in ab$.

\iind Also $\B_4(a,f_1,b,e)$, so $\B(a,f_1,e)$.

\iind We have $f_1 \apart b$, and so $f_1 \apart c \OR c \apart b$.~(1)

\iind Suppose $f_1 \apart c$.

\iiind Then $\apart\!(a,f_1,c)$,

\iiind so by axiom~2.6 $\B(f_1,a,c) \OR \B(a,f_1,c) \OR \B(a,c,f_1)$.~(2)

\iiind Suppose $\B(f_1,a,c)$.

\iiiind Then, with $\B(a,c,e)$, we have $\B_4(f_1,a,c,e)$, so $\B(f_1,a,e)$,

\iiiind contradicting $\B(a,f_1,e)$.

\iiind This shows that $\NOT\B(f_1,a,c)$.~(3)

\iiind Suppose $\B(a,f_1,c)$.

\iiiind Taking $f$ as $f_1$, we have $\exists f\ (\B(a,f,b) \and \B(a,f,c))$.

\iiind This shows that $\B(a,f_1,c) \imp \exists f\ (\B(a,f,b) \and
\B(a,f,c))$.~(4)

\iiind Suppose $\B(a,c,f_1)$.

\iiiind Choose a point $f$ such that $\B(a,f,c)$.

\iiiind Then $\B_4(a,f,c,f_1)$, so $\B(a,f,f_1)$,

\iiiind so, by $\B(a,f_1,b)$, we have $\B_4(a,f,f_1,b)$, so $\B(a,f,b)$.

\iiiind Thus $\exists f\ (\B(a,f,b) \and \B(a,f,c))$.

\iiind This shows that $\B(a,c,f_1) \imp \exists f\ (\B(a,f,b) \and
\B(a,f,c))$.~(5)

\iiind By (2), (3), (4) and (5), $\exists f\ (\B(a,f,b) \and \B(a,f,c))$.

\iind This shows that $f_1 \apart c \imp \exists f\ (\B(a,f,b) \and
\B(a,f,c))$.~(6)

\iind Suppose $c \apart b$.

\iiind Then $\apart\!(a,b,c)$,

\iiind so by axiom~2.6 $\B(c,a,b) \OR \B(a,c,b) \OR \B(a,b,c)$.~(7)

\iiind Suppose $\B(c,a,b)$.

\iiiind Then, with $\B(a,b,e)$, we have $\B_4(c,a,b,e)$, so $\B(c,a,e)$,

\iiiind contradicting $\B(a,c,e)$.

\iiind This shows that $\NOT\B(c,a,b)$.~(8)

\iiind Suppose $\B(a,c,b)$.

\iiiind Choose a point $f$ such that $\B(a,f,c)$.

\iiiind Then $\B_4(a,f,c,b)$, so $\B(a,f,b)$.

\iiiind Thus $\exists f\ (\B(a,f,b) \and \B(a,f,c))$.

\iiind This shows that $\B(a,c,b) \imp \exists f\ (\B(a,f,b) \and
\B(a,f,c))$.~(9)

\iiind Suppose $\B(a,b,c)$.

\iiiind Choose a point $f$ such that $\B(a,f,b)$.

\iiiind Then $\B_4(a,f,b,c)$, so $\B(a,f,c)$.

\iiiind Thus $\exists f\ (\B(a,f,b) \and \B(a,f,c))$.

\iiind This shows that $\B(a,b,c) \imp \exists f\ (\B(a,f,b) \and
\B(a,f,c))$.~(10)

\iiind By (7), (8), (9) and (10), $\exists f\ (\B(a,f,b) \and \B(a,f,c))$.

\iind This shows that $c \apart b \imp \exists f\ (\B(a,f,b) \and
\B(a,f,c))$.~(11)

\iind By (1), (6) and (11), $\exists f\ (\B(a,f,b) \and \B(a,f,c))$.

\ind This shows that $\exists e\ (\B(a,b,e) \and \B(a,c,e)) \imp
\exists f\ (\B(a,f,b) \and \B(a,f,c))$.

\ind \under{(d)$\imp$(a)}

\ind Suppose $\exists f\ (\B(a,f,b) \and \B(a,f,c))$.

\iind Choose such a point $f$.

\iind Choose a line $l \equiv ab$.

\iind Then $a,b,f,c \in l$,

\iind and $a \apart b,c$.

\iind Suppose $\B(b,a,c)$.

\iiind From $\B(a,f,b)$, we have $\B_4(b,f,a,c)$, so $\B(f,a,c)$,

\iiind contradicting $\B(a,f,c)$.

\iind This shows that $\NOT\B(b,a,c)$.

\iind So $b \sim_{al} c$.

\iind Thus $\exists l\ (a \in l \and b \sim_{al} c)$.

\ind This shows that $\exists f\ (\B(a,f,b) \and \B(a,f,c)) \imp \exists l\ (a
\in l \and b \sim_{al} c)$.

This shows that all four conditions are equivalent.

\medbreak

(ii)

Consider any point $a$.

\ind Consider any point $b$ such that $b \apart a$.

\iind Then $\exists c\ \B(a,c,b)$,

\iind so $b \sim_a b$.

\ind This shows that $\forall b\apart a\ b \sim_a b$.

\ind It is immediate that $\forall b,c\apart a\ (b \sim_a c \imp c \sim_a b)$.

\ind Consider any points $b,c,d$ such that $b,c,d \apart a$ and $b \sim_a c$
and $c \sim_a d$.

\iind Choose a point $e$ such that $\B(e,a,b)$ and $\B(e,a,c)$.

\iind Choose a point $f$ such that $\B(a,c,f)$ and $\B(a,d,f)$.

\iind Then $\B_4(e,a,c,f)$, so $\B(e,a,f)$,

\iind and so $\B_4(e,a,d,f)$, so $\B(e,a,d)$,

\iind so $b \sim_a d$.

\ind This shows that $\forall b,c,d\apart a\ (b \sim_a c \and c \sim_d d \imp b
\sim_a d)$.

\ind Thus $\sim_a$ is an equivalence relation on points apart from $a$.

This proves part~(ii).

\medbreak

(iii)

Consider any points $a,b,c$ such that $\B(a,b,c)$.

\ind Choose a point $d$ such that $\B(a,d,b)$.

\ind Then $\B_4(a,d,b,c)$, so $\B(a,d,c)$,

\ind and so $b \sim_a c$.

This shows that $\forall a,b,c\ (\B(a,b,c) \imp b \sim_a c)$.

\medbreak

(iv)

Consider any points $a,b,c$ such that $b \sim_a c$.

\ind Choose a line $l$ such that $a \in l$ and $b \sim_{al} c$.

\ind Then $b,c \in l\sm a$ and $\NOT\B(b,a,c)$.

This shows that $\forall a,b,c\ (b \sim_a c \imp \NOT\B(b,a,c))$.

\medbreak

(v)

Consider any plane $P$, any line $l$, and any point $a$, such that $P \meets_a
l$, and any points $b,c\in l$.

\ind Suppose $b \sim_a c$.

\iind Choose a line $m$ such that $b \sim_{am} c$.

\iind Then $a \apart b$ and $a,b \in l,m$,

\iind so $l = m$,

\iind so $b \sim_{al} c$,

\iind so by theorem~2.19(ii) $b \sim_P c$.

\ind This shows that $b \sim_a c \imp b \sim_P c$.

\ind Conversely suppose $b \sim_P c$.

\iind Then by theorem~2.19(ii) $b \sim_{al} c$,

\iind so $b \sim_a c$.

\ind This shows that $b \sim_P c \imp b \sim_a c$.

\ind Thus $b \sim_a c \iff b \sim_P c$.

This shows that $\forall P\ \forall l\ \forall a\ (P \meets_a l \imp \forall
b,c\from l\ (b \sim_a c \iff b \sim_P c))$.

\medbreak

(vi)

Consider any plane $P$, any lines $l,m\liesin P$ such that $l \apart m$, any
point $a\from l,m$, and any points $b,c\from m$.

\ind Then $b,c \in P$ and $l \meets_a m$.

\ind By theorem~2.16(i) choose a plane $Q$ such that $P \meets_l Q$.

\ind Then $a \in l \liesin Q$.

\ind By theorem~1.4(i) choose a point $d\from m$ such that $d \apart a$.

\ind Then $d \out l$ and $d \in m \liesin P$, so $d \out Q$, so $m \liesout Q$.

\ind By part~(v) and theorem~2.16(ii), $b \sim_a c \iff b \sim_Q c \iff b
\sim_{lP} c$.

This shows that $\forall P\ \forall^\# l,m\liesin P\ \forall a\from l,m\ \forall
b,c\from m\ (b \sim_a c \iff b \sim_{lP} c)$.

\medbreak

(vii)

Consider any plane $P$, any line $l \liesin P$, any point $a\from l$, and any
points $b,c\from P$, such that $b \sim_a c$ and $b \out l$.

\ind Choose a line $m$ such that $a \in m$ and $b \sim_{am} c$.

\ind Then $b,c \in m$ and $b,c \apart a$, so $m \liesin P$,

\ind and since $b \out l$ this gives $l \apart m$,

\ind so by part~(vi) $b \sim_{lP} c$.

This shows that $\forall P\ \forall l\liesin P\ \forall a\from l\ \forall
b,c\from P\ (b \sim_a c \and b \out l \imp b \sim_{lP} c)$.

\medbreak

(viii)

Consider any points $a,b,c,d$ such that $\B(a,c,b)$ and $c \sim_a d$ and $c
\sim_b d$.

\ind Since $c \sim_a d$, choose a point $e$ such that $\B(e,a,c)$ and
$\B(e,a,d)$.

\ind Choose a line $l \equiv ab$.

\ind Then $c,e,d \in l$.

\ind Also, $\apart\!(a,b,d)$,

\ind so by axiom~2.6 $\B(d,a,b) \OR \B(a,d,b) \OR \B(a,b,d)$.~(1)

\ind Suppose $\B(d,a,b)$.

\iind Together with $\B(a,c,b)$ this gives $\B_4(d,a,c,b)$, so $\B(d,a,c)$,

\iind so $d \simapart_{al} c$,

\iind contrary to the hypothesis $c \sim_a d$.

\ind This shows that $\NOT\B(d,a,b)$.~(2)

\ind Suppose $\B(a,b,d)$.

\iind Together with $\B(a,c,b)$ this gives $\B_4(a,c,b,d)$, so $\B(c,b,d)$,

\iind so $c \simapart_{bl} d$,

\iind contrary to the hypothesis $c \sim_b d$.

\ind This shows that $\NOT\B(a,b,d)$.~(3)

\ind By (1), (2) and (3), $\B(a,d,b)$.

This shows that $\forall a,b,c,d\ (\B(a,c,b) \and c \sim_a d \and c \sim_b d
\imp \B(a,d,b))$.

\medbreak

(ix)

Consider any points $a,b$ such that $a \apart b$, and any point $c\from ab$.

\ind Choose a point $d$ such that $\B(d,a,b)$ and a point $e$ such that
$\B(a,b,e)$.

\ind Then $d,e \in ab$,

\ind so by theorem~2.1(vi) $\B(d,a,c) \OR \B(c,b,e)$.

\ind If $\B(d,a,c)$ then $c \sim_a b$.

\ind If $\B(c,b,e)$ then $c \sim_b a$.

\ind So $c \sim_a b \OR c \sim_b a$.

This shows that $\forall^\#a,b\ \forall c\from ab\ (c \sim_a b \OR c \sim_b a)$.

\medbreak

(x)

Consider any points $a,b,c$.

\ind Suppose $c \sim_a b$ and $c \sim_b a$.

\iind Then $a \apart b$,

\iind so choose a point $d$ such that $\B(a,d,b)$.

\iind By part~(iii) $d \sim_a b \sim_a c$ and $d \sim_b a \sim_b c$,

\iind so by part~(viii) $\B(a,c,b)$.

\ind This shows that $c \sim_a b \and c \sim_b a \imp \B(a,c,b)$.

\ind By part~(iii) $\B(a,c,b) \imp c \sim_a b \and c \sim_b a$.

This shows that $\forall a,b,c\ (c \sim_a b \and c \sim_b a \iff \B(a,c,b))$.

\medbreak

(xi)

Consider any points $a,b,c$ such that $b \sim_a c$.

\ind Suppose $b \apart c$.

\iind Choose a line $l$ such that $a \in l$ and $b \sim_{al} c$.

\iind Then $a,b,c \in l$ and $\apart\!(a,b,c)$,

\iind so by axiom~2.6 $\B(b,a,c) \OR \B(a,b,c) \OR \B(a,c,b)$,

\iind but by part~(iv) we can rule out $\B(b,a,c)$,

\iind so $\B(a,b,c) \OR \B(a,c,b)$.

\ind This shows that $b \apart c \imp \B(a,b,c) \OR \B(a,c,b)$.

\ind Conversely $\B(a,b,c) \OR \B(a,c,b) \imp b \apart c$.

This shows that $\forall a,b,c\ (b \sim_a c \imp (b \apart c \iff \B(a,b,c) \OR
\B(a,c,b)))$. \qed }

\theorem 2.24.

\item{(i)} $\forall P\ \forall a,b,c,d\from P\ (a \apart b,c,d \and
\apart\!(ab,ac,ad) \imp b \simapart_{ad,P} c \OR c \simapart_{ab,P} d \OR d
\simapart_{ac,P} b)$

\item{(ii)} $\forall P\ \forall a,b,c,d\from P\ (a \apart b \and c \sim_{ab,P}
d \imp (b \sim_{ac,P} d \iff b \simapart_{ad,P} c))$

\item{(iii)} $\forall P\ \forall a,b,c,d\from P\ (a \apart b,c \and c
\simapart_{ab,P} d \and b \simapart_{ac,P} d \imp b \simapart_{ad,P} c)$

\item{(iv)} $\forall P\ \forall l\liesin P\ \forall a\from l\
\forall b,c,d\from P\ (a \apart b,d \and b \sim_{lP} c,d \and b
\simapart_{ad,P} c \imp c \sim_{ab,P} d)$

\indentedlayout{

\proof

(i)

Consider any plane $P$ and points $a,b,c,d\from P$ such that $a \apart b,c,d$
and $\apart\!(ab,ac,ad)$.

\ind Then $ab \meets_a ac$ and $ac \meets_a ad$ and $ad \meets_a ab$,

\ind so $b \out ac,ad$ and $c \out ab,ad$ and $d \out ab,ac$.

\ind Choose a point $b^*$ such that $\B(b^*,a,b)$.

\ind Then $b^* \in ab \liesin P$,

\ind and $c,d \out ab = ab^*$,

\ind so $b^* \out ac,ad$.

\ind Thus $b \simapart_{ac,P} b^*$ and $b \simapart_{ad,P} b^*$.

\ind Now, $b \simapart_{ad,P} c \OR b \sim_{ad,P} c$.~(1)

\ind Suppose $b \sim_{ad,P} c$.

\iind Then $b^* \simapart_{ad,P} c$,

\iind so choose a point $e\from ad$ such $\B(b^*,e,c)$.

\iind Since $c \in b^*c$ and $c \out ab$, we have $b^*c \apart ab$,

\iind so $b^*c \meets_{b^*} ab$,

\iind so $e \out ab$.

\iind Also, by theorem~2.17(vii), $e \sim_{ac,P} b^* \simapart_{ac,P} b$,

\iind so by theorem~2.17(iii) $e \simapart_{ac,P} d \OR d \simapart_{ac,P}
b$.~(2)

\iind Suppose $e \simapart_{ac,P} d$.

\iiind Then choose a point $f\from ac$ such that $\B(e,f,d)$,

\iiind and note that $f \in de = ad$.

\iiind Now, since $ac \meets_a ad$, we have $f = a$,

\iiind so $\B(d,a,e)$,

\iiind so $d \simapart_{ab,P} e$.

\iiind On the other hand, applying theorem~2.17(vii) to $\B(b^*,e,c)$ gives
$e \sim_{ab,P} c$,

\iiind so $c \simapart_{ab,P} d$.

\iind This shows that $e \simapart_{ac,P} d \imp c \simapart_{ab,P} d$.~(3)

\iind By (2) and (3), $c \simapart_{ab,P} d \OR d \simapart_{ac,P} b$.

\ind This shows that $b \sim_{ad,P} c \imp c \simapart_{ab,P} d \OR
d \simapart_{ac,P} b$.~(4)

\ind By (1) and (4), $b \simapart_{ad,P} c \OR c \simapart_{ab,P} d \OR
d \simapart_{ac,P} b$.

This shows that $\forall P\ \forall a,b,c,d\from P\ (a \apart b,c,d \and
\apart\!(ab,ac,ad) \imp b \simapart_{ad,P} c \OR c \simapart_{ab,P} d \OR d
\simapart_{ac,P} b)$.

\medbreak

(ii)

Consider any plane $P$ and any points $a,b,c,d\from P$ such that $a \apart b$
and $c \sim_{ab,P} d$.

\ind Then $c,d \out ab$, so $c,d \apart a$.

\ind Suppose $b \sim_{ac,P} d$.

\iind Then $d \out ac$,

\iind so $\apart\!(ab,ac,ad)$,

\iind so by part~(i) $b \simapart_{ad,P} c \OR c \simapart_{ab,P} d \OR d
\simapart_{ac,P} b$,

\iind so in fact $b \simapart_{ad,P} c$.

\ind This shows that $b \sim_{ac,P} d \imp b \simapart_{ad,P} c$.~(1)

\ind Suppose $b \simapart_{ad,P} c$.

\iind Then $c \out ad$,

\iind so $\apart\!(ab,ac,ad)$.

\iind Choose a point $b^*$ such that $\B(b^*,a,b)$.

\iind Then $b^* \in ab \liesin P$,

\iind and $c,d \out ab = ab^*$, so $b,b^* \out ac,ad$,

\iind so $b^* \simapart_{ac,P} b$ and $b^* \simapart_{ad,P} b \simapart_{ad,P}
c$.

\iind Also, $ab^*= ab$, so $c \sim_{ab^*,P} d$ and $\apart\!(ab^*,ac,ad)$,

\iind so by part~(i) $b^* \simapart_{ad,P} c \OR c \simapart_{ab^*,P} d \OR d
\simapart_{ac,P} b^*$,

\iind so in fact $d \simapart_{ac,P} b^*$.

\iind giving $b \simapart_{ac,P} b^* \simapart_{ac,P} d$.

\ind This shows that $b \simapart_{ad,P} c \imp b \sim_{ac,P} d$.~(2)

\ind By (1) and (2), $b \sim_{ac,P} d \iff b \simapart_{ad,P} c$.

This shows that $\forall P\ \forall a,b,c,d\from P\ (a \apart b \and c
\sim_{ab,P} d \imp (b \sim_{ac,P} d \iff b \simapart_{ad,P} c))$.

\medbreak

(iii)

Consider any plane $P$ and any points $a,b,c,d\from P$ such that $a \apart b,c$
and $c \simapart_{ab,P} d$ and $b \simapart_{ac,P} d$.

\ind Choose a point $c^*$ such that $\B(c^*,a,c)$.

\ind Then $c^* \in ac \liesin P$,

\ind and $b,d \out ac = ac^*$, so $c^*,c \out ab,ad$,

\ind so $c^* \simapart_{ab,P} c \simapart_{ab,P} d$ and $c^* \simapart_{ad,P}
c$;

\ind and since $ac=ac^*$ we have $b \simapart_{ac^*,P} d$,

\ind so by part~(ii) $b \sim_{ad,P} c^* \simapart_{ad,P} c$.

This shows that $\forall P\ \forall a,b,c,d\from P\ (a \apart b,c \and c
\simapart_{ab,P} d \and b \simapart_{ac,P} d \imp b \simapart_{ad,P} c)$.

\medbreak

(iv)

Consider any plane $P$, any line $l\liesin P$, any point $a\from l$, and any
points $b,c,d\from P$ such that $a \apart b,d$ and $b \sim_{lP} c,d$ and $b
\simapart_{ad,P} c$.

\ind Choose a point $e\from ad$ such that $\B(b,e,c)$.

\ind Then $a,e \in P$.

\ind Since $b \sim_{lP} c$, theorem~2.17(vi) gives $e \sim_{lP} c$,

\ind so $e \out l$,

\ind so $e \apart a$.

\ind Also, since $b \simapart_{ad,P} c$, we have $b \out ad = ae$,

\ind so $a \out be = bc$,

\ind so $c \out ab$,

\ind so by theorem~2.17(vii) $c \sim_{ab,P} e$.

\ind Also, $b \out ad$ and $d \out l$,

\ind so $ab,l \apart ad$.

\ind From above we have $e \sim_{lP} c \sim_{lP} b \sim_{lP} d$

\ind so by theorem~2.23(vi) $e \sim_a d$,

\ind so by theorem~2.23(vi) again $e \sim_{ab,P} d$,

\ind so $c \sim_{ab,P} e \sim_{ab,P} d$.

This shows that $\forall P\ \forall l\liesin P\ \forall a\from l\ \forall
b,c,d\from P\ (a \apart b,d \and b \sim_{lP} c,d \and b \simapart_{ad,P} c \imp
c \sim_{ab,P} d)$. \qed }

\theorem 2.25. $\forall P\ \forall a,b,c,d\from P\ (a \apart b,c,d \and b
\sim_{ac,P} d \imp \exists l\ \exists e,f\ (c,e,f\in l \and \B(a,e,b) \and
\B(a,f,d)))$

\indentedlayout{

\proof

Consider any plane $P$ and points $a,b,c,d\from P$ such that $a \apart b,c,d$
and $b \sim_{ac,P} d$.

\ind Then $b,d \out ac$, so $ac \apart ad$ and $b \apart c$,

\ind so choose a point $g_1$ such that $\B(c,b,g_1)$,

\ind and a point $g_2$ such that $\B(b,g_1,g_2)$.

\ind Then $\B_4(c,b,g_1,g_2)$, so $\B(c,b,g_2)$.

\ind Since $b \out ac$, $a \out bc = g_1g_2$,

\ind so $g_2 \out ag_1$,

\ind so $ag_1 \apart ag_2$,

\ind so $ag_1 \meets_a ag_2$,

\ind so $d \out ag_1;ag_2$.

\ind Choose a point $g$ as $g_1$ or $g_2$ such that $d \out ag$.

\ind Then $g \apart a$ and $ad \apart ag$ and $\B(c,b,g)$ and
$g \in bc \liesin P$.

\ind Also, since $a \out bc = bg$, we have $c,g \out ab$,

\ind so $c \simapart_{ab,P} g$.

\ind Also, since $a \out bc = cg$, we have $g \out ac$ and $ac \apart ag$.

\ind So by theorem~2.17(vii) $g \sim_{ac,P} b \sim_{ac,P} d$.

\ind Also, since $a \out bc = cg = bg$, we have $b,c \out ag$,

\ind so by theorem~2.17(vii) $b \sim_{ag,P} c$.

\ind Now, $d \sim_{ag,P} b \OR d \simapart_{ag,P} b$.~(1)

\ind Suppose $d \sim_{ag,P} b$.

\iind Then $d \sim_{ag,P} c$,

\iind so, since also $g \sim_{ac,P} d$ and $\apart\!(ac,ad,ag)$, theorem~2.24(i)
gives $c \simapart_{ad,P} g$.

\iind so choose a point $d^* \from ad$ such that $\B(c,d^*,g)$.

\iind Then $d^* \in ad \liesin P$,

\iind and by theorem~2.17(vii) $d^* \sim_{ac,P} g \sim_{ac,P} d$,

\iind hence, since $ac \apart ad$, theorem~2.23(vi) gives $d^* \sim_a d$,

\iind so choose a point $f$ such that $\B(a,f,d^*)$ and $\B(a,f,d)$.

\iind Then $f \in ad \liesin P$.

\iind We know $a \out bc = cg = cd^*$,

\iind so $c \out ad^* = af$,

\iind so $c \apart f$.

\iind Choose a line $l \equiv cf \liesin P$.

\iind Since $c \out af=d^*f$,

\iind we have $a,d^* \out cf \equiv l$,

\iind so $a \simapart_{lP} d^*$.

\iind Also, $f \out cd^*=cg$,

\iind so $g \out cf \equiv l$,

\iind so by theorem~2.17(vii) $d^* \sim_{lP} g \sim_{lP} b$,

\iind so $a \simapart_{lP} b$,

\iind so choose a point $e\from l$ such that $\B(a,e,b)$.

\iind Thus $\exists l\ \exists e,f\ (c,e,f \in l \and \B(a,e,b) \and
\B(a,f,d))$.

\ind This shows that $d \sim_{ag,P} b \imp \exists l\ \exists e,f\ (c,e,f \in l
\and \B(a,e,b) \and \B(a,f,d))$.~(2)

\ind Suppose $d \simapart_{ag,P} b$.

\iind Since $a \apart b,g$ and $b \sim_{ac,P} d,g$, theorem~2.24(iv) gives
$d \sim_{ab,P} g$,

\iind and since $c \simapart_{ab,P} g$ this gives $c \simapart_{ab,P} d$,

\iind so choose a point $b^*\from ab$ such that $\B(c,b^*,d)$.

\iind Then $b^* \in ab \liesin P$,

\iind and, since $d \out ac$, theorem~2.17(vii) gives $b^* \sim_{ac,P} d
\sim_{ac,P} b$.

\iind Also $b \out ac$, so $ac \apart ab$,

\iind so by theorem~2.23(vi) $b^* \sim_a b$,

\iind so choose a point $e$ such that $\B(a,e,b^*)$ and $\B(a,e,b)$.

\iind Then $e \in ab \liesin P$,

\iind and $c \out ab = ae$, so $c \apart e$,

\iind so choose a line $l \equiv ce \liesin P$.

\iind Then $a \out ce \equiv l$.

\iind Also, $c \out ab = ae = b^*e$,

\iind so $e \out cb^* = cd$,

\iind so $d,b^* \out ce \equiv l$,

\iind so, since $\B(a,e,b^*)$ and $\B(c,b^*,d)$, theorem~2.17(vii) gives
$a \simapart_{lP} b^* \sim_{lP} d$,

\iind so choose a point $f \in l$ such that $\B(a,f,d)$.

\iind Thus $\exists l\ \exists e,f\ (c,e,f \in l \and \B(a,e,b) \and
\B(a,f,d))$.

\ind This shows that $d \simapart_{ag,P} b \imp \exists l\ \exists e,f\ (c,e,f
\in l \and \B(a,e,b) \and \B(a,f,d))$.~(3)

\ind By (1), (2) and (3), $\exists l\ \exists e,f\ (c,e,f \in l \and \B(a,e,b)
\and \B(a,f,d))$.

This shows that $\forall P\ \forall a,b,c,d\from P\ (a \apart b,c,d \and b
\sim_{ac,P} d \imp \exists l\ \exists e,f\ (c,e,f\in l \and \B(a,e,b) \and
\B(a,f,d)))$. \qed }

\theorem 2.26.

\item{(i)} $\forall P\ \forall^\# a,b\ (a \sim_P b \imp \forall c \from ab\
(\B(c,a,b) \OR \B(a,b,c) \OR c \sim_P a,b))$

\item{(ii)} $\forall P\ \forall l \liesin P\ \forall^\# a,b\from P\ (a
\sim_{lP} b \imp \forall c \from ab\ (\B(c,a,b) \OR \B(a,b,c) \OR c \sim_{lP}
a,b))$

\indentedlayout{

\proof

(i)

Consider any plane $P$, any separate points $a,b$ such that $a \sim_P b$, and
any point $c\from ab$.

\ind Then $a \out P$, so $a \apart c \OR c \out P$.

\ind Also, $b \out P$, so $b \apart c \OR c \out P$.

\ind Thus $a,b \apart c \OR c \out P$. (1)

\ind Suppose $a,b \apart c$.

\iind By axiom~2.6 $\B(c,a,b) \OR \B(a,b,c) \OR \B(b,c,a)$.

\iind By theorem~2.14(vi) $\B(b,c,a) \imp c \sim_P a,b$.

\ind This shows that $a,b \apart c \imp
\B(c,a,b) \OR \B(a,b,c) \OR c \sim_P a,b$. (2)

\ind Suppose $c \out P$.

\iind Then by theorem~2.14(v) $c \sim_P a \OR c \simapart_P a$. (3)

\iind If $c \sim_P a$ then $c \sim_P a,b$. (4)

\iind Suppose $c \simapart_P a$.

\iiind Choose a point $d\from P$ such that $\B(c,d,a)$.

\iiind Then $c \apart a$, so $d \in ca = ab$.

\iiind Since $a,b \out P$, $d \apart a,b$,

\iiind so $\apart\!(a,b,d)$.

\iiind Hence by axiom~2.6 $\B(d,a,b) \OR \B(a,b,d) \OR \B(b,d,a)$.

\iiind However, since $a \sim_P b$, we can rule out $\B(b,d,a)$.

\iiind Suppose $\B(d,a,b)$.

\iiiind Then by $\B(c,d,a)$ this gives $\B_4(c,d,a,b)$, so $\B(c,a,b)$.

\iiind This shows that $\B(d,a,b) \imp \B(c,a,b)$.

\iiind Suppose $\B(a,b,d)$.

\iiiind Since $\B(c,d,a)$ axiom~2.3 gives $\B(a,d,c)$,

\iiiind and so $\B_4(a,b,d,c)$, so $\B(a,b,c)$.

\iiind This shows that $\B(a,b,d) \imp \B(a,b,c)$.

\iiind Combining the cases gives $\B(c,a,b) \OR \B(a,b,c)$.

\iind This shows that $c \simapart_P a \imp \B(c,a,b) \OR \B(a,b,c)$. (5)

\iind By (3), (4) and (5), $\B(c,a,b) \OR \B(a,b,c) \OR c \sim_P a,b$.

\ind This shows that $c \out P \imp \B(c,a,b) \OR \B(a,b,c) \OR c \sim_P a,b$.
(6)

\ind By (1), (2) and (6), $\B(c,a,b) \OR \B(a,b,c) \OR c \sim_P a,b$.

This shows that $\forall P\ \forall^\# a,b\ (a \sim_P b \imp \forall c \from ab\
(\B(c,a,b) \OR \B(a,b,c) \OR c \sim_P a,b))$.

\medbreak

(ii)

Consider any plane $P$, any line $l \liesin P$, and any separate points
$a,b\from P$ such that $a \sim_{lP} b$.

\ind By theorem~2.16(i) choose a plane $Q$ such that $P \meets_l Q$.

\ind By theorem~2.16(ii) $a \sim_Q b$,

\ind so by part~(i) $\forall c \from ab\ (\B(c,a,b) \OR \B(a,b,c) \OR c \sim_Q
a,b)$,

\ind and so by theorem~2.16(ii) $\forall c \from ab\ (\B(c,a,b) \OR
\B(a,b,c) \OR c \sim_{lP} a,b)$,

This shows that $\forall P\ \forall l \liesin P\ \forall^\# a,b\from P\ (a
\sim_{lP} b \imp \forall c \from ab\ (\B(c,a,b) \OR \B(a,b,c) \OR c \sim_{lP}
a,b))$. \qed }

\defn A quaternary relation $\T$ on points is defined by
$$ \T(a,b,c,d) \ \iff\ \exists e,f\ (\B_4(e,a,b,f)
\and \B_4(e,c,d,f)). $$
(Informally, $\T(a,b,c,d)$ means that $a,b,c,d$ lie on one line and the
direction from $a$ to $b$ equals the direction from $c$ to $d$.)

\theorem 2.27.

\item{(i)} $\forall a,b,c,d\ (\T(a,b,c,d) \imp a \apart b \and c \apart d \and
ab=cd)$

\item{(ii)} $\forall a,b,c,d\ (\T(a,b,c,d) \imp \T(b,a,d,c))$

\item{(iii)} $\forall^\# a,b\ \T(a,b,a,b)$

\item{(iv)} $\forall a,b,c,d\ (\T(a,b,c,d) \imp \T(c,d,a,b))$

\item{(v)} $\forall a,b,c,d,e,f\ (\T(a,b,c,d) \and \T(c,d,e,f) \imp
\T(a,b,e,f))$

\item{(vi)} $\forall l\ \forall^\#a,b\from l\ \forall^\#c,d\from l\
(\T(a,b,c,d) \OR \T(b,a,c,d))$

\item{(vii)} $\forall a,b,c,d\ \NOT(\T(a,b,c,d) \and \T(b,a,c,d))$

\item{(viii)} $\forall a,b,c\ (\B(a,b,c) \iff \T(a,b,b,c))$

\item{(ix)} $\forall a,b,c\ (a \sim_c b \iff \T(c,a,c,b))$

\indentedlayout{

\proof

(i)

Consider any points $a,b,c,d$ such that $\T(a,b,c,d)$.

\ind Choose points $e,f$ such that $\B_4(e,a,b,f)$ and $\B_4(e,c,d,f)$.

\ind Then $a \apart b$ and $c \apart d$ and $e,f \apart a,b,c,d$.

\ind Also $\B(e,a,f)$, so $e \apart f$.

\ind Also $e,f \in ab,cd$, so $ab = ef = cd$.

This shows that $\forall a,b,c,d\ (\T(a,b,c,d) \imp a \apart b \and c \apart d
\and ab=cd)$.

\medbreak

(ii) is immediate.

\medbreak

(iii)

Consider any points $a,b$ such that $a \apart b$.

\ind By axiom~2.5 choose a point $e$ such that $\B(e,a,b)$ and a point $f$ such
that $\B(a,b,f)$,

\ind Then $\B_4(e,a,b,f)$, so $\T(a,b,a,b)$.

This shows that $\forall^\# a,b\ \T(a,b,a,b)$.

\medbreak

(iv) is immediate.

\medbreak

(v)

Consider any points $a,b,c,d,e,f$ such that $\T(a,b,c,d)$ and $\T(c,d,e,f)$.

\ind Choose points $g,g'$ such that $\B_4(g,a,b,g')$ and $\B_4(g,c,d,g')$.

\ind Choose points $h,h'$ such that $\B_4(h,c,d,h')$ and
$\B_4(h,e,f,h')$.

\ind Then $\B(g,a,g')$ and $\B(g,c,g')$ and $\B(h,c,h')$,

\ind so $g \apart g'$ and $h \apart h'$.

\ind Also $\B(g,c,d)$ and $\B(h,c,d)$, so $g \sim_c h$,

\ind so choose a point $i$ such that $\B(i,g,c)$ and $\B(i,h,c)$.

\ind Also $\B(c,d,g')$ and $\B(c,d,h')$, so $g' \sim_d h'$,

\ind so choose a point $i'$ such that $\B(d,g',i')$ and $\B(d,h',i')$.

\ind Now, since $\B(i,g,c)$ and $\B(g,c,g')$, we have $\B_4(i,g,c,g')$, so
$\B(i,g,g')$,

\ind so, since $\B(g,a,g')$, we have $\B_4(i,g,a,g')$, so $\B(i,g,a)$,

\ind but $\B(g,a,b)$, so $\B_4(i,g,a,b)$, so $\B(i,a,b)$.

\ind By a similar argument $\B(a,b,i')$.

\ind Hence similarly $\B(i,e,f)$ and $\B(e,f,i')$.

\ind Thus $\B_4(i,a,b,i')$ and $\B_4(i,e,f,i')$, and so $\T(a,b,e,f)$.

This shows that $\forall a,b,c,d,e,f\ (\T(a,b,c,d) \and \T(c,d,e,f) \imp
\T(a,b,e,f))$.

\medbreak

(vi)

Consider any line $l$ and any points $a,b,c,d\from l$ such that $a \apart b$ and
$c \apart d$.

\ind By theorem~2.11 choose points $e,f\from l$ such that $\B(e,a,f)$ and
$\B(e,b,f)$ and $\B(e,c,f)$ and $\B(e,d,f)$.

\ind Then $a \sim_f b$,

\ind so choose a point $g$ such that $\B(a,f,g)$ and $\B(b,f,g)$.

\ind Then by theorem~2.1(xi) $\B(a,b,f) \OR \B(b,a,f)$.

\ind Similarly $\B(c,d,f) \OR \B(d,c,f)$.

\ind Suppose $\B(a,b,f)$ and $\B(c,d,f)$.

\iind Since $\B(e,a,f)$ we have $\B_4(e,a,b,f)$.

\iind Since $\B(e,c,f)$ we have $\B_4(e,c,d,f)$.

\iind Thus $\T(a,b,c,d)$.

\ind This shows that $\B(a,b,f) \and \B(c,d,f) \imp \T(a,b,c,d)$.

\ind Similarly $\B(b,a,f) \and \B(c,d,f) \imp \T(b,a,c,d)$

\ind and $\B(a,b,f) \and \B(d,c,f) \imp \T(a,b,d,c)$

\ind and $\B(b,a,f) \and \B(d,c,f) \imp \T(b,a,d,c)$.

\ind By part~(ii) $\T(a,b,d,c) \imp \T(b,a,c,d)$ and $\T(b,a,d,c) \imp
\T(a,b,c,d)$.

\ind Hence $\T(a,b,c,d) \OR \T(b,a,c,d)$.

This shows that $\forall l\ \forall^\#a,b\from l\ \forall^\#c,d\from l\
(\T(a,b,c,d) \OR \T(b,a,c,d))$.

\medbreak

(vii)

Consider any points $a,b,c,d$ such that $\T(a,b,c,d)$ and $\T(b,a,c,d)$.

\ind By parts~(iv,v) $\T(a,b,b,a)$,

\ind so choose points $e,f$ such that $\B_4(e,a,b,f)$ and
$\B_4(e,b,a,f)$.

\ind Then $\B(e,a,b)$ and $\B(e,b,a)$,

\ind contradicting theorem~2.1(vii).

This shows that $\forall a,b,c,d\ \NOT(\T(a,b,c,d) \and \T(b,a,c,d))$.

\medbreak

(viii)

Consider any points $a,b,c$.

\ind Suppose $\B(a,b,c)$.

\iind By theorem~2.11 choose points $d,e$ such that $\B(d,a,e)$ and $\B(d,b,e)$
and $\B(d,c,e)$.

\iind Choose the line $l \equiv de$, giving $a,b,c,d,e \in l$.

\iind Now, $a \sim_d b$ and $a \apart b$,

\iind so by theorem~2.23(xi) $\B(d,a,b) \OR \B(d,b,a)$.

\iind Suppose $\B(d,a,b)$.

\iiind Then since $\B(a,b,c)$ we have $\B_4(d,a,b,c)$, so $\B(d,b,c)$,

\iiind so since $\B(d,c,e)$ this gives $\B_4(d,b,c,e)$.

\iiind Since $\B(d,a,b)$ and $\B(d,b,e)$, we have $\B_4(d,a,b,e)$.

\iiind Thus $\T(a,b,b,c)$.

\iind This shows that $\B(d,a,b) \imp \T(a,b,b,c)$.

\iind Suppose $\B(d,b,a)$.

\iiind Since $\B(d,a,e)$ we have $\B_4(d,b,a,e)$, so $\B_4(e,a,b,d)$, so
$\B(e,a,b)$,

\iiind so since $\B(a,b,c)$ this gives $\B_4(e,a,b,c)$, so $\B(e,b,c)$,

\iiind so since $\B(e,c,d)$ this gives $\B_4(e,b,c,d)$.

\iiind Thus $\T(a,b,b,c)$.

\iind This shows that $\B(d,b,a) \imp \T(a,b,b,c)$.

\iind Thus in both cases $\T(a,b,b,c)$.

\ind This shows that $\B(a,b,c) \imp \T(a,b,b,c)$.

\ind Suppose $\T(a,b,b,c)$.

\iind Choose points $e,f$ such that $\B_4(e,a,b,f)$ and
$\B_4(e,b,c,f)$.

\iind Then $\B(e,a,b)$ and $\B(e,b,c)$,

\iind so $\B_4(e,a,b,c)$, so $\B(a,b,c)$.

\ind This shows that $\T(a,b,b,c) \imp \B(a,b,c)$.

This shows that $\forall a,b,c\ (\B(a,b,c) \iff \T(a,b,b,c))$.

\medbreak

(ix)

Consider any points $a,b,c$.

\ind Suppose $a \sim_c b$.

\iind By the definition of $\sim_c$ choose a point $e$ such that $\B(e,c,a)$ and
$\B(e,c,b)$, and a point $f$ such that $\B(c,a,f)$ and $\B(c,b,f)$.

\iind Then $\B_4(e,c,a,f)$ and $\B_4(e,c,b,f)$,

\iind so $\T(c,a,c,b)$.

\ind This shows that $a \sim_c b \imp \T(c,a,c,b)$.

\ind Suppose $\T(c,a,c,b)$.

\iind Choose points $e,f$ such that $\B_4(e,c,a,f)$ and $\B_4(e,c,b,f)$,

\iind so $\B(e,c,a)$ and $\B(e,c,b)$.

\iind Then $a \sim_c b$.

\ind This shows that $\T(c,a,c,b) \imp a \sim_c b$.

This shows that $\forall a,b,c\ (a \sim_c b \iff \T(c,a,c,b))$. \qed }

\subhead{2.5. Parallel and meeting planes and lines}
Parallelism is really a concept of incidence geometry, so could have been
introduced in the previous chapter, but we would have been able to prove very
little about it at that stage.

\defn The planes $P,Q$ are \i{parallel}, $P \parallel Q$, iff
$\forall a\from P\ \forall b\from Q\ a \apart b$.

\defn The lines $l,m$ are \i{parallel}, $l \parallel m$, iff $\exists P\
l,m \liesin P \and \forall a\from l\ \forall b\from m\ a \apart b$

\defn A plane $P$ is \i{parallel} to a line $l$, $P \parallel l$ or $l
\parallel P$, iff $\forall a\from P\ \forall b\from l\ a \apart b$.

\theorem 2.28.

\item{(i)} $\forall P\ \forall^\# l,m\liesin P\ \forall a\from l\ \forall
b\from m\ (a \apart b \OR l \meets m)$

\item{(ii)} $\forall l\ \forall P\ (l \liesout P \imp
\forall a\from l\ \forall b\from P\ (a \apart b \OR P \meets l))$

\item{(iii)} $\forall^\# P,Q\ \forall a\from P\ \forall b\from Q\ (a \apart b
\OR P \meets Q)$

\item{(iv)} $\forall P\ \forall^\# l,m\liesin P\ \forall a\from l\ (a \out m
\OR l \meets m)$

\medskip\f
where part~(iv) assumes the linear form of the strong closest-point hypothesis
(lsCPH, see \S1.7).

\indentedlayout{

\proof I shall first prove part~(ii), then infer the other parts.

(ii)

Consider any line $l$ and plane $P$ such that $l \liesout P$.

\ind Consider any point $a\from l$.

\iind By theorem~1.4(i) choose a point $c_1\from l$ such that $c_1 \apart a$.

\iind Choose a point $c_2$ such that $\B(c_1,c_2,a)$.

\iind Then $c_2\in l$ and $\apart\!(c_1,c_2,a)$.

\iind By theorem~1.4(ii) choose a point $e\from P$ such that $e \out l$.

\iind Then $e \out l=c_1c_2$, so $e,c_1,c_2$ are contralinear.

\iind Since $l \liesout P$ choose a point $a'\from l$ such that $a' \out P$.

\iind Then $a' \in l=c_1c_2 \liesin ec_1c_2$, so $ec_1c_2 \apart P$,

\iind so by axiom~1.6 $e;c_1;c_2 \out P$,

\iind but in fact $e \in P$, so $c_1;c_2 \out P$.

\iind Choose $c$ as $c_1$ or $c_2$ such that $c \out P$.

\iind This gives $c \in l$ and $c \out P$ and $c \apart a$. (1)

\iind Choose a point $d_1$ such that $\B(c,a,d_1)$,

\iind and choose a point $d_2$ such that $\B(a,d_2,d_1)$.

\iind Then $d_1,d_2 \in l$,

\iind and $\B_4(c,a,d_2,d_1)$, so $\B(c,a,d_2)$.

\iind Now, $e \out l = d_1d_2$, so $e,d_1,d_2$ are contralinear,

\iind and since $d_1,d_2 \in l \liesin ec_1c_2$ we have $e,d_1,d_2 \in
ec_1c_2$,

\iind so by axiom~1.6 $e;d_1;d_2 \out P$,

\iind but in fact $e \in P$, so $d_1;d_2 \out P$.

\iind Choose a point $d$ as $d_1$ or $d_2$ such that $d \out P$.

\iind This gives (using (1)): $c,d \in l$ and $c,d \out P$ and $\B(c,a,d)$. (2)

\iind Now $e \out l = cd$, so $e,c,d$ are contralinear,

\iind so $d \out ec$. (3)

\iind Consider any point $b \from P$.

\iiind Since $e \out l$, we have $e \apart b \OR b \out l$. (4)

\iiind If $b \out l$ then $a \apart b$. (5)

\iiind Suppose $e \apart b$.

\iiiind Since $c \in l$ but $e \out l$, $e \apart c$,

\iiiind and, since $c \out P \contains eb$, we have $b \out ec$. (6)

\iiiind By theorem~2.7(iii) choose a plane $Q\apart bec,dec$ such that $ec
\liesin Q$.

\iiiind Then $Q \meets_{ec} bec$ and $Q \meets_{ec} dec$.

\iiiind Now, $b \in bec$ but $b \out ec$, so $b \out Q$,

\iiiind and $d \in dec$ but $d \out ec$ (by (3)), so $d \out Q$.

\iiiind Also, $c \in Q$ and $c \out P$ (by (2)), so $P \apart Q$,

\iiiind so, since $e \in P,Q$, we have $P \meets Q$,

\iiiind so choose the line $m$ such that $P \meets_m Q$,

\iiiind and note that $e \in m$.

\iiiind Since $d \out P$ (by (2)), $d \out m$,

\iiiind so by theorem~1.11(i) choose $R$ as the plane such that $d \in R$
and $m \liesin R$.

\iiiind Note that $e \in m \liesin R$.

\iiiind Since $d \in R$ but $d \out P,Q$, we have $P,Q \apart R$,

\iiiind so $P,Q \meets_m R$.

\iiiind Now, we know $c \out P \contains m$ (by (2)) but $c \in Q$, so $c \out
R$.

\iiiind Also, $b \out Q \contains m$ but $b \in P$, so $b \out R$.

\iiiind Hence $c \sim_R b \OR c \simapart_R b$, (7)

\iiiind and since $b,d \out Q$ we have $d \sim_Q b \OR d \simapart_Q b$. (8)

\iiiind Suppose $c \simapart_R b$.

\iiiiind By $\B(c,a,d)$ and theorem~2.14(vii), $c \sim_R a$,

\iiiiind so $a \simapart_R b$,

\iiiiind so $a \apart b$.

\iiiind This shows that $c \simapart_R b \imp a \apart b$. (9)

\iiiind Similarly $d \simapart_Q b \imp a \apart b$. (10)

\iiiind Suppose $c \sim_R b$ and $d \sim_Q b$.

\iiiiind Choose a point $f$ such that $\B(b,e,f)$.

\iiiiind Since $b,e \in P$, we also have $f \in P$.

\iiiiind Since $b \in be$ but $b \out Q,R$, we have $be \liesout Q,R$.

\iiiiind Then, since $e \in Q,R$, this gives $be \meets_e Q, R$,

\iiiiind so, since $f \in be$ but $f \apart e$, this gives $f \out Q,R$.

\iiiiind So $b \simapart_Q f$ and $b \simapart_R f$,

\iiiiind so $d \simapart_Q f$ and $c \simapart_R f$.

\iiiiind So choose a point $g\from R$ such that $\B(c,g,f)$.

\iiiiind Then by theorem~2.14(vii) $f \sim_Q g$,

\iiiiind so $d \simapart_Q g$,

\iiiiind so choose a point $h\from Q$ such that $\B(d,h,g)$.

\iiiiind Since $d,g \from R$, we have $h \in dg \liesin R$ also,

\iiiiind so since $Q \meets_m R$ this gives $h \in m \liesin P$.

\iiiiind Moreover, $g \out Q \contains m$,

\iiiiind and, since $g \in R$ and $P \meets_m R$, we have $g \out P$;

\iiiiind and, since also $d \out P$ (by (2)), we have $d \simapart_P g$.

\iiiiind Now, since $\B(c,g,f)$ and $f \in P$ and $c \out P$, theorem~2.14(vii)
gives $c \sim_P g$,

\iiiiind and hence $c \simapart_P d$,

\iiiiind so choose a point $i\from P$ such that $\B(c,i,d)$.

\iiiiind Since $c,d \in l$ (by (2)) we also have $i \in l$.

\iiiiind Thus we have $\exists i\ i\in l,P$

\iiiiind and hence $P \meets l$.

\iiiind This shows that $c \sim_R b \and d \sim_Q b \imp P \meets l$. (11)

\iiiind By (7), (8), (9), (10) and (11), $a \apart b \OR P \meets l$.

\iiind This shows that $e \apart b \imp a \apart b \OR P \meets l$. (12)

\iiind By (4), (5) and (12), $a \apart b \OR P \meets l$.

\iind This shows that $\forall b\from P\ (a \apart b \OR P \meets l)$.

\ind This shows that $\forall a\from l\ \forall b\from P\ (a \apart b \OR
P \meets l)$.

This shows that $\forall l\ \forall P\ (l \liesout P \imp \forall a\from l\
\forall b\from P\ (a \apart b \OR P \meets l))$.

\medbreak

(i)

Consider any plane $P$ and lines $l,m \liesin P$ such that $l \apart m$.

\ind Since $m\liesin P$, use theorem~1.19(ii) to choose a plane $Q$ such that $P
\meets_m Q$.

\ind By theorem~1.1(i) choose a point $a\from l$ such that $a \out m$.

\ind Then $a \in l \liesin P$, so $a \out Q$,

\ind so $l \liesout Q$.

\ind Then by part~(ii) $\forall a\from l\ \forall b\from Q\ (a \apart b \OR Q
\meets l)$,

\ind and since $m \liesin Q$ this implies $\forall a\from l\ \forall b\from m\
(a \apart b \OR Q \meets l)$. (1)

\ind Suppose $Q \meets l$.

\iind Choose the point $d$ such that $Q \meets_d l$.

\iind Then $d \in l\liesin P$,

\iind and, since $P \meets_m Q$, $d \in m$,

\iind which gives $\exists d\ d \in l,m$,

\iind and hence $l \meets m$.

\ind This shows that $Q \meets l \imp l \meets m$. (2)

\ind By (1) and (2), $\forall a\from l\ \forall b\from m\ (a \apart b \OR l
\meets m)$.

This shows that $\forall P\ \forall^\# l,m\liesin P\ \forall a\from l\ \forall
b\from m\ (a \apart b \OR l \meets m)$.

\medbreak

(iii)

Consider any separate planes $P,Q$.

\ind Consider any points $a\from P$ and $b\from Q$.

\iind By theorem~1.1(iii) choose a point $c\from P$ such that $c \out Q$.

\iind Then $c \apart a \OR a \out Q$. (1)

\iind Suppose $c \apart a$.

\iiind Choose the line $l \equiv ac \liesin P$.

\iiind Since $c \in l$ and $c \out Q$ this gives $l \liesout Q$,

\iiind so, by part~(ii), $a \apart b \OR Q \meets l$. (2)

\iiind Suppose $Q \meets l$.

\iiiind Choose the point $d$ such that $Q \meets_d l$.

\iiiind Since $l \liesin P$ this gives $d \in P,Q$,

\iiiind and so $P \meets Q$.

\iiind This shows that $Q \meets l \imp P \meets Q$. (3)

\iiind By (2) and (3), $a \apart b \OR P \meets Q$.

\iind This shows that $c \apart a \imp a \apart b \OR P \meets Q$. (4)

\iind Moreover, since $b \in Q$ we have $a \out Q \imp a \apart b$. (5)

\iind By (1), (4) and (5), $a \apart b \OR P \meets Q$.

\ind This shows that $\forall a\from P\ \forall b\from Q\ (a \apart b \OR P
\meets Q)$.

This shows that $\forall^\# P,Q\ \forall a\from P\ \forall b\from Q\ (a \apart b
\OR P \meets Q)$.

\medbreak

(iv)

Assuming lsCPH, consider any plane $P$, any separate lines $l,m \liesin P$, and
any point $a \from l$.

\ind By lsCPH choose a point $b\from m$ such that $a \apart b \imp a \out m$.

\ind Part~(i) gives $a \apart b \OR l \meets m$,

\ind so $a \out m \OR l \meets m$.

This shows that $\forall P\ \forall^\# l,m\liesin P\ \forall a\from l\ (a \out m
\OR l \meets m)$. \qed }

\theorem 2.29. Weak counterexample to $\forall^\#l,m\ \forall a\from l\
\forall b\from m\ (a \apart b \OR l \meets m)$.

\indentedlayout{

\proof

Choose the standard triple model of incidence-order geometry, $\IOG(\Cal R)$,
based on the real numbers.

I shall show that $\forall^\#l,m\ \forall a\from l\ \forall b\from m\ (a \apart
b \OR l \meets m)$ implies $\forall t:\R\ (t \apart 0 \OR t = 0)$.

Suppose that $\forall^\#l,m\ \forall a\from l\ \forall b\from m\ (a \apart b \OR
l \meets m)$.

\ind Consider any $t:\R$.

\iind Choose the lines $l \equiv ((0,0,0),(1,0,0))$ and $m \equiv
((0,0,t),(0,1,t))$.

\iind Then $(1,0,0)-(0,0,0) = (1,0,0) \propapart (0,1,0) = (0,1,t)-(0,0,t)$,

\iind so $l \apart m$.

\iind Choose the points $a \equiv (0,0,0) \in l$ and $b \equiv (0,0,t) \in m$.

\iind By hypothesis $a \apart b \OR l \meets m$.

\iind If $a \apart b$ then $t \apart 0$.

\iind Suppose $l \meets m$.

\iiind Choose the point $c$ such that $l \meets_c m$.

\iiind Then $c-(0,0,0) \propto (1,0,0)-(0,0,0)$, i.e., $c \propto (1,0,0)$,

\iiind so $c_3=0$.

\iiind Also, $c-(0,0,t) \propto (0,1,t)-(0,0,t)$, i.e., $(c_1,c_2,c_3-t)
\propto (0,1,0)$,

\iiind so $c_3-t=0$.

\iiind Thus $t=0$.

\iind This shows that $l \meets m \imp t=0$.

\iind Thus $t \apart 0 \OR t = 0$.

\ind This shows that $\forall t:\R\ (t \apart 0 \OR t = 0)$.

This shows that $\forall^\#l,m\ \forall a\from l\ \forall b\from m\ (a \apart b
\OR l \meets m) \imp \forall t:\R\ ({t \apart 0} \OR t = 0)$. \qed }

\theorem 2.30. Assuming psCPH, the following conditions are equivalent,
for any planes $P,Q$. Merely assuming pwCPH, (a)--(c) are equivalent.

\item{(a)} $P \parallel Q$

\item{(b)} $\forall a\from P\ a \out Q$

\item{(c)} $\forall b\from Q\ b \out P$

\item{(d)} $\forall c\ c \out P; Q$

\indentedlayout{

\proof

\under{(a)$\imp$(d) (assuming psCPH)}

Suppose (a).

\ind Consider any point $c$.

\iind By psCPH choose a point $a\from P$ such that $c \apart a \imp c \out P$,

\iind and choose a point $b\from Q$ such that $c \apart b \imp c \out Q$.

\iind By (a), $a \apart b$,

\iind so $a \apart c \OR c \apart b$.

\iind Hence $c \out P \OR c \out Q$.

\ind This shows that $\forall c\ c \out P;Q$, i.e., (d).

This shows that (a)$\imp$(d).

\under{(a)$\imp$(b) (assuming pwCPH)}

Suppose (a).

\ind Consider any point $a\from P$.

\iind By (a), $\forall b\from Q\ a \apart b$,

\iind so by pwCPH $a \out Q$.

\ind This shows that $\forall a\from P\ a \out Q$, i.e., (b).

This shows that (a)$\imp$(b).

\under{(a)$\imp$(c) (assuming pwCPH)} is similar.

\under{(d)$\imp$(c)} is immediate.

\under{(d)$\imp$(b)} is also immediate.

\under{(b)$\imp$(a)}

Suppose (b).

\ind Consider any points $a\from P$ and $b\from Q$.

\iind By (b), $a \out Q$,

\iind so $a \apart b$.

\ind This shows that $\forall a\from P\ \forall b\from Q\ a \apart b$, i.e.,
(a).

This shows that (b)$\imp$(a).

\under{(c)$\imp$(a)} is similar. \qed }

\theorem 2.31. (Assuming psCPH in part~(viii))

\item{(i)} $\forall P,Q\ (P \meets Q \imp Q \meets P)$

\item{(ii)} $\forall P,Q\ \NOT (P \meets Q \and P \parallel Q)$

\item{(iii)} $\forall^\# P,Q\ (\NOT\; P \meets Q \iff P \parallel Q)$

\item{(iv)} $\forall P,Q\ (P \parallel Q \imp Q \parallel P)$

\item{(v)} $\forall P,Q,R\ (P \meets R \imp P \apart Q \OR Q \meets R)$
\qquad ($\meets$ respects apartness)

\item{(vi)} $\forall P,Q,R\ (P=Q \and Q \meets R \imp P \meets R)$
\qquad ($\meets$ respects equality)

\item{(vii)} $\forall P,Q,R\ (P=Q \and Q \parallel R \imp P \parallel R)$
\qquad ($\parallel$ respects equality)

\item{(viii)} $\forall P,Q\ \forall l\ (P \parallel Q \imp l \liesout P;Q)$

\indentedlayout{

\proof

(i) is immediate.

\medbreak

(ii)

Consider any planes $P,Q$ such that $P \meets Q$ and $P \parallel Q$.

\ind Since $P \meets Q$ choose the line $l$ such that $P \meets_l Q$, and
choose a point $a \in l$.

\ind From the definition of $P \parallel Q$ this implies $a \apart a$,

\ind which is false.

This shows that $\forall P,Q\ \NOT (P \meets Q \and P \parallel Q)$.

\medbreak

(iii)

Consider any planes $P,Q$ such that $P \apart Q$.

\ind Suppose $\NOT\; P \meets Q$.

\iind By theorem~2.28(iii) $\forall a\from P \ \forall b\from Q\ (a \apart b
\OR P \meets Q)$,

\iind so $\forall a\from P \ \forall b\from Q\ a \apart b$,

\iind i.e., $P \parallel Q$.

\ind This shows that $\NOT\; P \meets Q \imp P \parallel Q$.

\ind Conversely, by part~(ii), $P \parallel Q \imp \NOT\; P \meets Q$.

This shows that $\forall^\# P,Q\ (\NOT\; P \meets Q \iff P \parallel Q)$.

\medbreak

(iv) is immediate.

\medbreak

(v)

Consider any planes $P,Q,R$ such that $P \meets R$.

\ind Then $P \apart R$,

\ind so $P \apart Q \OR Q \apart R$. (1)

\ind Suppose $Q \apart R$.

\iind Choose a point $a\from P,R$.

\iind By theorem~1.10(iv) choose a line $l\liesin R$ such that $a \out l$.

\iind Choose points $b_1,b_2 \from l$ such that $b_1 \apart b_2$,

\iind giving $b_1,b_2 \apart a$ and $b_1,b_2 \in R$.

\iind Choose a point $b_3$ such that $\B(b_2,b_3,a)$,

\iind giving $b_3 \apart a$ and $b_3 \in b_2a \liesin R$.

\iind Since $a \out l = b_1b_2$, we have $b_1 \out ab_2 = b_2b_3$,

\iind so $b_1,b_2,b_3$ are contralinear.

\iind Since $Q \apart R$, axiom~1.6 gives $b_1;b_2;b_3 \out Q$.

\iind Choose a point $b$ as one of $b_1,b_2,b_3$ such that $b \out Q$,

\iind giving $b \apart a$ and $b \in R$.

\iind Choose a point $c_1$ such that $\B(b,a,c_1)$,

\iind giving $c_1 \in ab \liesin R$.

\iind Choose a point $c_2$ such that $\B(a,c_2,c_1)$,

\iind giving $c_2 \in ab \liesin R$,

\iind and also $\B_4(b,a,c_2,c_1)$, so $\B(b,a,c_2)$.

\iind By theorem~1.4(ii) choose a point $d\from Q$ such that $d \out ab=c_1c_2$.

\iind Thus $d,c_1,c_2$ are contralinear.

\iind Now, $b \in c_1c_2 \liesin dc_1c_2$ but $b \out Q$, so $dc_1c_2 \apart
Q$,

\iind so by axiom~1.6 $d;c_1;c_2 \out Q$;

\iind but in fact $d \in Q$, so $c_1;c_2 \out Q$.

\iind Choose a point $c$ as one of $c_1,c_2$ such that $c \out Q$,

\iind giving $c \in R$ and $\B(b,a,c)$.

\iind In summary, $b,c \in R$ and $b,c \out Q$ and $\B(b,a,c)$. (2)

\iind Then $b \sim_Q c \OR b \simapart_Q c$. (3)

\iind Suppose $b \sim_Q c$.

\iiind Thus, since $\B(b,a,c)$, by definition $a \out Q$,

\iiind and since $a \in P$ this gives $P \apart Q$.

\iind This shows that $b \sim_Q c \imp P \apart Q$. (4)

\iind Suppose $b \simapart_Q c$.

\iiind Then choose a point $e\from Q$ such that $\B(b,e,c)$.

\iiind Since $bc \liesin R$ we have $e \in R$.

\iiind Thus $\exists e\ e \in Q,R$,

\iiind so $Q \meets R$.

\iind This shows that $b \simapart_Q c \imp Q \meets R$. (5)

\iind By (3), (4) and (5), $P \apart Q \OR Q \meets R$.

\ind This shows that $Q \apart R \imp P \apart Q \OR Q \meets R$. (6)

\ind By (1) and (6), $P \apart Q \OR Q \meets R$.

This shows that $\forall P,Q,R\ (P \meets R \imp P \apart Q \OR Q \meets R)$.

\medbreak

(vi)

Consider any planes $P,Q,R$ such that $P=Q$ and $Q \meets R$.

\ind Then $P = Q \apart R$.

\ind Choose a point $a \from Q,R$.

\ind Then $a \in P$ too.

\ind So $P \meets R$.

This shows that $\forall P,Q,R\ (P=Q \and Q \meets R \imp P \meets R)$.

\medbreak

(vii)

Consider any planes $P,Q,R$ such that $P=Q$ and $Q \parallel R$.

\ind Thus $\forall a\from Q\ \forall b\from R\ a \apart b$.

\ind Since $P=Q$ this implies $\forall a\from P\ \forall b\from R\ a \apart b$,

\ind i.e., $P \parallel R$.

This shows that $\forall P,Q,R\ (P=Q \and Q \parallel R \imp P \parallel R)$.

\medbreak

(viii) (Assume psCPH.)

Consider any planes $P,Q$ and any line $l$ such that $P \parallel Q$.

\ind By axiom~1.4 choose a point $a \from l$.

\ind Assuming psCPH, $a \out P;Q$,

\ind giving $l \liesout P;Q$.

This shows that $\forall P,Q\ \forall l\ (P \parallel Q \imp l \liesout P;Q)$.
\qed }

\theorem 2.32. Assuming lsCPH, the following conditions are equivalent,
for any lines $l,m$. Merely assuming lwCPH, (a)--(c) are equivalent.

\item{(a)} $l \parallel m$

\item{(b)} $\exists P\ l,m \liesin P \and \forall a\from l\ a \out m$

\item{(c)} $\exists P\ l,m \liesin P \and \forall b\from m\ b \out l$

\item{(d)} $\exists P\ l,m \liesin P \and \forall c\ c \out l; m$

\proof Just like theorem~2.30, with $P,Q$ replaced by $l,m$. The conjunct
$\exists P\ l,m \liesin P$ is present in each of the four conditions and does
not affect the proof. \qed

\theorem 2.33.

\item{(i)} $\forall l,m\ (l \meets m \imp m \meets l)$

\item{(ii)} $\forall l,m\ \NOT (l \meets m \and l \parallel m)$

\item{(iii)} $\forall P\ \forall^\# l,m\liesin P\ (\NOT\; l \meets m \iff l
\parallel m)$

\item{(iv)} $\forall l,m\ (l \parallel m \imp m \parallel l)$

\item{(v)} $\forall P\ \forall l,m,n\liesin P\ (l \meets n \imp l \apart m \OR
m \meets n)$ \qquad ($\meets$ respects apartness in $P$)

\item{(vi)} $\forall l,m,n\ (l=m \and m \meets n \imp l \meets n)$
\qquad ($\meets$ respects equality)

\item{(vii)} $\forall l,m,n\ (l=m \and m \parallel n \imp l \parallel n)$
\qquad ($\parallel$ respects equality)

\indentedlayout{

\proof

(i) is immediate.

\medbreak

(ii)

Consider any lines $l,m$ such that $l \meets m$ and $l \parallel m$.

\ind Choose the point $a$ such that $l \meets_a m$.

\ind From the definition of $l \parallel m$ this implies $a \apart a$,

\ind which is false.

This shows that $\forall l,m\ \NOT (l \meets m \and l \parallel m)$.

\medbreak

(iii)

Consider any plane $P$ and any lines $l,m \liesin P$ such that $l \apart m$.

\ind Suppose $\NOT\; l \meets m$.

\iind By theorem~2.28(i) $\forall a\from l\ \forall b\from m\ (a \apart b \OR l
\meets m)$,

\iind so $\forall a\from l\ \forall b\from m\ a \apart b$,

\iind so $l \parallel m$.

\ind This shows that $\NOT\; l \meets m \imp l \parallel m$.

\ind Conversely, by part~(ii), $l \parallel m \imp \NOT\; l \meets m$.

This shows that $\forall P\ \forall^\# l,m\liesin P\ (\NOT\; l \meets m \iff l
\parallel m)$.

\medbreak

(iv) is immediate.

\medbreak

(v)

Consider any plane $P$ and any lines $l,m,n\liesin P$ such that $l \meets n$.

\ind Choose the point $a$ such that $l \meets_a n$.

\ind Now, $l \apart n$, so $l \apart m \OR m \apart n$. (1)

\ind Suppose $m \apart n$.

\iind By theorem~1.4(i) choose a point $b_1 \from n$ such that $b_1 \apart a$.

\iind Choose a point $b_2$ such that $\B(a,b_1,b_2)$.

\iind Then $\apart\!(a,b_1,b_2)$ and $b_2 \in n$,

\iind so, since $m \apart n$, axiom~1.6 gives $b_1;b_2 \out m$.

\iind Choose a point $b$ as $b_1$ or $b_2$, such that $b \out m$.

\iind Thus $b \in n$ and $b \apart a$.

\iind Choose a point $c_1$ such that $\B(b,a,c_1)$,

\iind and choose a point $c_2$ such that $\B(a,c_1,c_2)$.

\iind Then $\apart\!(a,c_1,c_2)$ and $c_1,c_2 \in n$,

\iind and $\B_4(b,a,c_1,c_2)$, so $\B(b,a,c_2)$,

\iind so by axiom~1.6 $c_1;c_2 \out m$.

\iind Choose a point $c$ as $c_1$ or $c_2$, such that $c \out m$.

\iind Thus $c \in n$ and $\B(b,a,c)$.

\iind Since $b,c \in n \liesin P$ but $b,c \out m$, we have $b \sim_{mP} c \OR
b \simapart_{mP} c$. (2)

\iind Suppose $b \sim_{mP} c$.

\iiind Since $\B(b,a,c)$ this gives $a \out m$,

\iiind so, since $a \in l$, this implies $l \apart m$.

\iind This shows that $b \sim_{mP} c \imp l \apart m$. (3)

\iind Suppose $b \simapart_{mP} c$.

\iiind Choose a point $d\from m$ such that $\B(b,d,c)$.

\iiind Since $b,c \in n$ this implies $d \in n$,

\iiind so $m \meets n$.

\iind This shows that $b \simapart_{mP} c \imp m \meets n$. (4)

\iind By (2), (3) and (4), $l \apart m \OR m \meets n$.

\ind This shows that $m \apart n \imp l \apart m \OR m \meets n$. (5)

\ind By (1) and (5), $l \apart m \OR m \meets n$.

This shows that $\forall P\ \forall l,m,n\liesin P\ (l \meets n \imp l \apart m
\OR m \meets n)$.

\medbreak

(vi)

Consider any lines $l,m,n$ such that $l=m$ and $m \meets n$.

\ind Then $m \apart n$,

\ind so $l \apart n$.

\ind Choose the point $a$ such that $m \meets_a n$.

\ind Then $a \in l$,

\ind so $l \meets n$.

This shows that $\forall l,m,n\ (l=m \and m \meets n \imp l \meets n)$.

\medbreak

(vii)

Consider any lines $l,m,n$ such that $l=m$ and $m \parallel n$.

\ind Choose a plane $P$ such that $m,n \liesin P$.

\ind Then $l \liesin P$ also.

\ind Moreover, $\forall a\from m\ \forall b\from n\ a \apart b$,

\ind so $\forall a\from l\ \forall b\from n\ a \apart b$,

\ind so $l \parallel n$.

This shows that $\forall l,m,n\ (l=m \and m \parallel n \imp l \parallel n)$.
\qed }

\theorem 2.34. Assuming lsCPH, the following conditions are equivalent, for any
line $l$ and plane $P$. Merely assuming lwCPH, (a)--(c) are equivalent.

\item{(a)} $P \parallel l$

\item{(b)} $\forall a\from l\ a \out P$

\item{(c)} $\forall b\from P\ b \out l$

\item{(d)} $\forall c\ c \out P;l$

\proof Just like theorem~2.30, with $P,Q$ replaced by $P,l$. \qed

\theorem 2.35. (Assuming lsCPH in part~(iii))

\item{(i)} $\forall P\ \forall l\ \NOT (P \meets l \and P \parallel l)$

\item{(ii)} $\forall P\ \forall l\ (l \liesout P \imp
(\NOT\; P \meets l \iff P \parallel l))$

\item{(iii)} $\forall P\ \forall l,m\ (P \meets m \imp P \meets l \OR
l \apart m)$\qquad ($\meets$ respects apartness)

\item{(iv)} $\forall P,Q\ \forall l\ (P \meets l \imp P \apart Q \OR Q
\meets l)$\qquad ($\meets$ respects apartness)

\item{(v)} $\forall P\ \forall l,m\ (P \meets l \and l=m \imp P \meets m)$
\qquad ($\meets$ respects equality)

\item{(vi)} $\forall P,Q\ \forall l\ (P=Q \and Q \meets l\imp P \meets l)$
\qquad ($\meets$ respects equality)

\item{(vii)} $\forall P\ \forall l,m\ (P \parallel l \and l=m \imp P \parallel
m)$ \qquad ($\parallel$ respects equality)

\item{(viii)} $\forall P,Q\ \forall l\ (P=Q \and Q \parallel l \imp P \parallel
l)$ \qquad ($\parallel$ respects equality)

\indentedlayout{

\proof

(i)

Consider any plane $P$ and any line $l$ such that $P \meets l$ and $l \parallel
P$.

\ind Choose the point $a$ such that $P \meets_a l$.

\ind From the definition of $P \parallel l$ this implies $a \apart a$,

\ind which is false.

This shows that $\forall P\ \forall l\ \NOT (P \meets l \and P \parallel l)$.

\medbreak

(ii)

Consider any plane $P$ and any line $l$ such that $l \liesout P$.

\ind Suppose $\NOT\; P \meets l$.

\iind By theorem~2.28(ii) $\forall a\from l\ \forall b\from P\ (a \apart b \OR
P \meets l)$,

\iind so $\forall a\from l\ \forall b\from P\ a \apart b$,

\iind so $P \parallel l$.

\ind This shows that $\NOT\; P \meets l \imp P \parallel l$.

\ind Conversely, by part~(i), $P \parallel l \imp \NOT\; P \meets l$.

This shows that $\forall P\ \forall l\ (l \liesout P \imp (\NOT\; P \meets l
\iff P \parallel l))$.

\medbreak

(iii)

Consider any plane $P$ and any lines $l,m$ such that $P \meets m$.

\ind Choose the point $a$ such that $P \meets_a m$.

\ind By lsCPH, choose a point $b\from l$ such that $a \apart b \imp a \out
l$.~(1)

\ind We have $m \liesout P$, so $m \apart l \OR l \liesout P$. (2)

\ind Suppose $l \liesout P$.

\iind Since $a \in P$ and $b \in l$, theorem~2.28(ii) gives $a \apart b \OR P
\meets l$. (3)

\iind Suppose $a \apart b$.

\iiind Then by (1) $a \out l$,

\iiind and since $a \in m$ this implies $l \apart m$.

\iind This shows that $a \apart b \imp l \apart m$. (4)

\iind By (3) and (4), $P \meets l \OR l \apart m$.

\ind This shows that $l \liesout P \imp P \meets l \OR l \apart m$. (5)

\ind By (2) and (5), $P \meets l \OR l \apart m$.

This shows that $\forall P\ \forall l,m\ (P \meets m \imp P \meets l \OR l
\apart m)$.

\medbreak

(iv)

Consider any planes $P,Q$ and any line $l$ such that $P \meets l$.

\ind Choose the point $a$ such that $P \meets_a l$.

\ind Now, $l \liesout P$, so by theorem~1.13 $l \liesout Q \OR Q \apart P$. (1)

\ind Suppose $l \liesout Q$.

\iind By theorem~1.4(i) choose $b_1 \from l$ such that $b_1 \apart a$.

\iind Choose a point $b_2$ such that $\B(a,b_1,b_2)$.

\iind Then $\apart\!(a,b_1,b_2)$ and $b_2 \in l$.

\iind Since $l \liesout Q$ we have $b_1;b_2 \out Q$.

\iind Choose a point $b$ as $b_1$ or $b_2$, such that $b \out Q$.

\iind This gives $b \in l$ and $b \apart a$.

\iind Choose a point $c_1$ such that $\B(b,a,c_1)$,

\iind and a point $c_2$ such that $\B(a,c_1,c_2)$.

\iind Then $\apart\!(a,c_1,c_2)$ and $c_1,c_2 \in l$,

\iind and $\B(b,a,c_1,c_2)$, so $\B(b,a,c_2)$.

\iind Since $l \liesout Q$ we have $c_1;c_2 \out Q$.

\iind Choose a point $c$ as $c_1$ or $c_2$, such that $c \out Q$.

\iind This gives $c \in l$ and $\B(b,a,c)$.

\iind Since $b,c \out Q$ we have $b \sim_Q c \OR b \simapart_Q c$. (2)

\iind Suppose $b \sim_Q c$.

\iiind Since $\B(b,a,c)$ this means that $a \out Q$,

\iiind and since $a \in P$ this gives $P \apart Q$.

\iind This shows that $b \sim_P c \imp P \apart Q$. (3)

\iind Suppose $b \simapart_Q c$.

\iiind Choose a point $d\from Q$ such that $\B(b,d,c)$.

\iiind Since $b,c \in l$ this implies $d \in l$,

\iiind which shows that $Q \meets l$.

\iind This shows that $b \simapart_Q c \imp Q \meets l$. (4)

\iind By (2), (3) and (4), $P \apart Q \OR Q \meets l$.

\ind This shows that $l \liesout Q \imp P \apart Q \OR Q \meets l$. (5)

\ind By (1) and (5), $P \apart Q \OR Q \meets l$.

This shows that $\forall P,Q\ \forall l\ (P \meets l \imp P \apart Q \OR Q
\meets l)$.

\medbreak

(v)

Consider any plane $P$ and any lines $l,m$ such that $P \meets l$ and $l=m$.

\ind Then $l \liesout P$,

\ind so $m \liesout P$.

\ind Choose the point $a$ such that $P \meets_a l$.

\ind Then $a \in m$ also,

\ind so $P \meets m$.

This shows that $\forall P\ \forall l,m\ (P \meets l \and l=m\imp P \meets m)$.

\medbreak

(vi)

Consider any planes $P,Q$ and any line $l$ such that $P=Q$ and $Q \meets l$.

\ind Then $l \liesout Q$,

\ind so $l \liesout P$.

\ind Choose the point $a$ such that $Q \meets_a l$.

\ind Then $a \in P$ also,

\ind so $P \meets l$.

This shows that $\forall P,Q\ \forall l\ (P=Q \and Q \meets l \imp P \meets l)$.

\medbreak

(vii)

Consider any plane $P$ and any lines $l,m$ such that $P \parallel l$ and $l=m$.

\ind Then $\forall a\from P\ \forall b\from l\ a \apart b$,

\ind so $\forall a\from P\ \forall b\from m\ a \apart b$,

\ind i.e., $P \parallel m$.

This shows that $\forall P\ \forall l,m\ (P \parallel l \and l=m \imp P
\parallel m)$.

\medbreak

(viii)

Consider any planes $P,Q$ and any lines $l$ such that $P=Q$ and $Q \parallel l$.

\ind Then $\forall a\from Q\ \forall b\from l\ a \apart b$,

\ind so $\forall a\from P\ \forall b\from l\ a \apart b$,

\ind i.e., $P \parallel l$.

This shows that $\forall P,Q\ \forall l\ (P=Q \and Q \parallel l \imp P
\parallel l)$. \qed }

\theorem 2.36. (Assuming lwCPH in parts~(iv,viii,ix))

\item{(i)} $\forall P,Q\ \forall l,m\ \forall a\ (P \meets_l Q \and m \liesin Q
\imp (l \meets_a m \iff P \meets_a m))$

\item{(ii)} $\forall P,Q\ \forall m\ (m \liesin Q \and P \meets m \imp P \meets
Q)$

\item{(iii)} $\forall P,Q,R\ \forall l,m\ (P \meets_l R \and Q \meets_m R \and
l \meets m \imp P \meets Q)$

\item{(iv)} $\forall P,R\ \forall l,m\ (P \meets_l R \and m \liesin R \imp (l
\parallel m \iff P \parallel m))$

\item{(v)} $\forall P,Q\ \forall m\ (m \liesin Q \and P \parallel Q \imp P
\parallel m)$

\item{(vi)} $\forall P,Q,R\ \forall l,m\ (P \meets_l R \and Q \meets_m R \and P
\parallel Q \imp l \parallel m)$

\item{(vii)} $\forall P,Q\ \forall l,m\ (P \meets_l Q \and m \meets l \imp m
\meets P;Q)$

\item{(viii)} $\forall P\ \forall l,m\ (l \parallel m \and m \liesin P \and
\exists a\ a \in P,l \imp l \liesin P)$

\item{(ix)} $\forall P\ \forall l,m\ (l \liesin P \and m \liesout P \and l
\parallel m \imp P \parallel m)$

\indentedlayout{

\proof

(i)

Consider any planes $P,Q$, any lines $l,m$, and any point $a$, such that $P
\meets_l Q$ and $m \liesin Q$.

\ind Suppose $l \meets_a m$.

\iind Then $l \apart m$,

\iind so by theorem~1.1(i) choose a point $b \in m$ such that $b \out l$.

\iind Then $b \in Q$, so $b \out P$,

\iind so $m \liesout P$.

\iind We have $a \in l \liesin P$ and $a \in m$,

\iind so $P \meets_a m$.

\ind This shows that $l \meets_a m \imp P \meets_a m$.

\ind Conversely, suppose $P \meets_a m$.

\iind Then $m \liesout P$, so choose a point $b\in m$ such that $b \out P$.

\iind Then $b \out l$,

\iind so $l \apart m$.

\iind Also $a \in P$ and $a \in m \liesin Q$,

\iind so $a \in l$,

\iind so $l \meets_a m$.

\ind This shows that $P \meets_a m \imp l \meets_a m$.

This shows that $\forall P,Q\ \forall l,m\ \forall a\ (P \meets_l Q \and m
\liesin Q \imp (l \meets_a m \iff P \meets_a m))$.

\medbreak

(ii)

Consider any planes $P,Q$ and any line $m$ such that $m \liesin Q$ and $P \meets
m$.

\ind Since $m \liesout P$ choose a point $a \in m$ such that $a \out P$.

\ind Then $a \in Q$,

\ind so $P \apart Q$.

\ind Also, choose the point $b$ such that $P \meets_b m$.

\ind Then $b \in Q$,

\ind so $P \meets Q$.

This shows that $\forall P,Q\ \forall m\ (m \liesin Q \and P \meets m \imp P
\meets Q)$.

\medbreak

(iii)

Consider any planes $P,Q,R$ and any lines $l,m$ such that $P \meets_l R$ and $Q
\meets_m R$ and $l \meets m$.

\ind Choose the point $a$ such that $l \meets_a m$.

\ind Then $l \apart m$,

\ind so by theorem~1.1(i) choose a point $b \in m$ such that $b \out l$.

\ind Then $b \in Q,R$, so $b \out P$,

\ind so $P \apart Q$.

\ind Also $a \in l \liesin P$ and $a \in m \liesin Q$.

\ind Thus $P \meets Q$.

This shows that $\forall P,Q,R\ \forall l,m\ (P \meets_l R \and Q \meets_m R
\and l \meets m \imp P \meets Q)$.

\medbreak

(iv) (Assume lwCPH.)

Consider any planes $P,R$ and any lines $l,m$ such that $P \meets_l R$ and $m
\liesin R$.

\ind Suppose $l \parallel m$.

\iind Consider any point $b \from m$.

\iiind Then by theorem~2.32 (which requires lwCPH) $b \out l$,

\iiind but $b \in m \liesin R$,

\iiind so $b \out P$.

\iind This shows that $\forall b\from m\ b \out P$,

\iind and so $P \parallel m$.

\ind This shows that $l \parallel m \imp P \parallel m$.

\ind Conversely, suppose $P \parallel m$.

\iind Then $\forall a\from P\ \forall b\from m\ a \apart b$,

\iind so, since $l \liesin P$, we have $\forall a\from l\ \forall b\from m\ a
\apart b$.

\iind Note that $l,m \liesin R$.

\iind Hence $l \parallel m$.

\ind This shows that $P \parallel m \imp l \parallel m$.

This shows that $\forall P,R\ \forall l,m\ (P \meets_l R \and m \liesin R \imp
(l \parallel m \iff P \parallel m))$.

\medbreak

(v)

Consider any planes $P,Q$ and any line $m$ such that $m \liesin Q$ and $P
\parallel Q$.

\ind Then $\forall a\from P\ \forall b\from Q\ a \apart b$,

\ind so $\forall a\from P\ \forall b\from m\ a \apart b$,

\ind so $P \parallel m$.

This shows that $\forall P,Q\ \forall m\ (m \liesin Q \and P \parallel Q \imp P
\parallel m)$.

\medbreak

(vi)

Consider any planes $P,Q,R$ and any lines $l,m$ such that $P \meets_l R$ and $Q
\meets_m R$ and $P \parallel Q$.

\ind Then $l,m \liesin R$.

\ind Also, $\forall a\from P\ \forall b\from Q\ a \apart b$,

\ind so, since $l \liesin P$ and $m \liesin Q$, we have
$\forall a\from l\ \forall b\from m\ a \apart b$,

\ind so $l \parallel m$.

This shows that $\forall P,Q,R\ \forall l,m\ (P \meets_l R \and Q \meets_m R
\and P \parallel Q \imp l \parallel m)$.

\medbreak

(vii)

Consider any planes $P,Q$ and any lines $l,m$ such that $P \meets_l Q$ and $m
\meets l$.

\ind Then $m \apart l$,

\ind so by theorem~1.19(iii) $m \liesout P;Q$.

\ind Choose the point $a$ such that $m \meets_a l$.

\ind Then $a \in l \liesin P,Q$.

\ind So $m \meets P;Q$.

This shows that $\forall P,Q\ \forall l,m\ (P \meets_l Q \and m \meets l \imp m
\meets P;Q)$.

\medbreak

(viii) (Assume lwCPH.)

Consider any plane $P$ and any lines $l,m$, such that $l \parallel m$ and $m
\liesin P$ and $\exists a\ a \in P,l$.

\ind Since $l \parallel m$, choose a plane $Q$ such that $l,m \liesin Q$.

\ind Choose a point $a\in P,l$.

\ind Since $a \in l$ and $l \parallel m$ it follows by theorem~2.32 (and
lwCPH) that $a \out m$.

\ind Since $m \liesin P,Q$ and $a \in P$ and $a \in l \liesin Q$,
theorem~1.11(i) gives $P=Q$.

\ind Thus $l \liesin P$.

This shows that $\forall P\ \forall l,m\ (l \parallel m \and m \liesin P \and
\exists a\ a \in P,l \imp l \liesin P)$.

\medbreak

(ix) (Assume lwCPH.)

Consider any plane $P$ and any lines $l,m$ such that $l \liesin P$ and $m
\liesout P$ and $l \parallel m$.

\ind Since $l \parallel m$ choose a plane $Q$ such that $l,m \liesin Q$.

\ind Since $m \liesout P$ and $m \liesin Q$ we have $P \apart Q$,

\ind so $P \meets_l Q$,

\ind so by part~(iv) $P \parallel m$.

This shows that $\forall P\ \forall l,m\ (l \liesin P \and m \liesout P \and l
\parallel m \imp P \parallel m)$. \qed }

\theorem 2.37. (Assuming lwCPH)

\item{(i)} $\forall P,Q\ (P \parallel Q \imp \forall a,b\from Q\ a \sim_P b)$

\item{(ii)} $\forall P\ \forall l,m \liesin P\ (l \parallel m \imp \forall
a,b\from l\ a \sim_{mP} b)$

\item{(iii)} $\forall P\ \forall l\ (P \parallel l \imp \forall a,b\from l\ a
\sim_P b)$

\indentedlayout{

\proof

(i)

Consider any planes $P,Q$ such that $P \parallel Q$, and any points $a,b\from
Q$.

\ind Then, by theorem~2.30 (which requires the lwCPH), $a,b \out P$.

\ind Consider any point $c$ such that $\B(a,c,b)$.

\iind Then $a \apart b$,

\iind and $c \in ab \liesin Q$,

\iind so, by theorem~2.30 (which requires lwCPH), $c \out P$.

\ind This shows that $\forall c\ (\B(a,c,b) \imp c \out P)$,

\ind so $a \sim_P b$.

This shows that $\forall P,Q\ (P \parallel Q \imp \forall a,b\from Q\ a \sim_P
b)$.

\medbreak

(ii)

Consider any plane $P$, any lines $l,m \liesin P$ such that $l \parallel m$, and
any points $a,b\from l$.

\ind Then $a,b \in l \liesin P$ and, by theorem~2.32 (which requires lwCPH),
$a,b \out m$.

\ind Consider any point $c$ such that $\B(a,c,b)$.

\iind Then $a \apart b$,

\iind so $l = ab$,

\iind so $c \in l$,

\iind so, by theorem~2.32 (which requires lwCPH), $c \out m$.

\ind This shows that $\forall c\ \B(a,c,b) \imp c \out m$,

\ind so $a \sim_{mP} b$.

This shows that $\forall P\ \forall l,m \liesin P\ (l \parallel m \imp \forall
a,b\from l\ a \sim_{mP} b)$.

\medbreak

(iii)

Consider any plane $P$, any line $l$ such that $P \parallel l$, and any points
$a,b\from l$.

\ind Then, by theorem~2.34 (which requires lwCPH), $a,b \out P$.

\ind Consider any point $c$ such that $\B(a,c,b)$.

\iind Then $a \apart b$,

\iind so $l = ab$,

\iind so $c \in l$,

\iind so, by theorem~2.34 (which requires lwCPH), $c \out P$.

\ind This shows that $\forall c\ \B(a,c,b) \imp c \out P$,

\ind so $a \sim_P b$.

This shows that $\forall P\ \forall l\ (P \parallel l \imp \forall a,b\from l\ a
\sim_P b)$. \qed }

\subhead{2.6. Line segments}

\defn A \i{line segment}, $\seg ab$, is a pair of points $(a,b)$, with
apartness and equality relations defined by
$$\eqalign{
\seg ab \apart \seg cd &\iff (a \apart c \OR b \apart d) \AND (a \apart d \OR b
\apart c) \cr
\seg ab = \seg cd &\iff \NOT\, \seg ab \apart \seg cd.
}$$
The \i{endpoints} of $\seg ab$ are $a$ and $b$.

\theorem 2.38.

\item{(i)} The line segments form a sharp set.

\item{(ii)} $\forall a,b,c\ (\seg ab \apart \seg ac \iff b \apart c
\iff \seg ba \apart \seg ca)$

\item{(iii)} $\forall^\# a,b\ \forall c,d\ (\seg ab = \seg cd \iff (a=c \and
b=d) \OR (a=d \and b=c))$

\item{(iv)} $\forall a,b\ \seg ab = \seg ba$

\indentedlayout{

\proof

(i)

Note that $\seg ab \apart \seg cd$ is equivalent to $a \apart c,d \OR c \apart
a,b \OR d \apart a,b \OR b \apart c,d$.

There are four conditions (a)--(d) to check for a sharp set.

\smallbreak

(a) It is immediate that $\forall\seg ab\ \seg ab=\seg ab$.

\smallbreak

(b)

Consider any line segments $\seg ab$ and $\seg cd$ such that $\seg ab \apart
\seg cd$.

\ind Then $(a \apart c \OR b \apart d) \AND (a \apart d \OR b \apart c)$,

\ind so $(c \apart a \OR d \apart b) \AND (c \apart b \OR d \apart a)$,

\ind so $\seg cd \apart \seg ab$.

This shows that $\forall\seg ab,\seg cd\ (\seg ab \apart \seg cd \imp \seg cd
\apart \seg ab)$.

\smallbreak

(c)

Consider any line segments $\seg ab$, $\seg cd$ and $\seg ef$ such that $\seg ab
\apart \seg ef$.

\ind Then $a \apart e,f \OR e \apart a,b \OR f \apart a,b \OR b \apart e,f$.

\ind Suppose $a \apart e,f$.

\iind This condition implies
$$ (a \apart c \OR c \apart e) \AND (a \apart d \OR d \apart e) \AND
(a \apart c \OR c \apart f) \AND (a \apart d \OR d \apart f) $$
\iind which is equivalent to
$$ (a \apart c \OR c \apart e,f) \AND (a \apart d \OR d \apart e,f) $$
\iind which implies
$$ (a \apart c \OR \seg cd \apart \seg ef) \AND (a \apart d \OR \seg cd \apart
\seg ef) $$
\iind which is equivalent to
$$ a \apart c,d \OR \seg cd \apart \seg ef $$
\iind which implies $\seg ab \apart \seg cd \OR \seg cd \apart \seg ef$.

\ind This shows that $a \apart e,f \imp \seg ab \apart \seg cd \OR \seg cd
\apart \seg ef$.

\ind Similarly $e \apart a,b$ and $f \apart a,b$ and $b
\apart e,f$ also imply $\seg ab \apart \seg cd \OR \seg cd \apart \seg ef$.

\ind Thus in all cases $\seg ab \apart \seg cd \OR \seg cd \apart \seg ef$.

This shows that $\forall\seg ab,\seg cd,\seg ef\ (\seg ab \apart \seg ef \imp
\seg ab \apart \seg cd \OR \seg cd \apart \seg ef)$.

\smallbreak

(d) By definition $\forall\seg ab,\seg cd\ (\NOT\, \seg ab \apart \seg cd \iff
\seg ab = \seg cd)$.

\smallbreak

This verifies that line segments form a sharp set.

\medbreak

(ii)

Consider any points $a,b,c$.

\ind Suppose $\seg ab \apart \seg ac$.

\iind This means $(a \apart a \OR b \apart c) \and (a \apart c \OR b \apart
a)$,

\iind which implies $b \apart c$.

\ind This shows that $\seg ab \apart \seg ac \imp b \apart c$.

\ind Suppose $b \apart c$.

\iind Then $b \apart a \OR a \apart c$,

\iind so $(a \apart a \OR b \apart c) \and (a \apart c \OR b \apart
a)$,

\iind so $\seg ab \apart \seg ac$.

\ind This shows that $b \apart c \imp \seg ab \apart \seg ac$.

\ind Similarly $b \apart c \iff \seg ba \apart \seg ca$.

This shows that $\forall a,b,c\ (\seg ab \apart \seg ac \iff b \apart c \iff
\seg ba \apart \seg ca)$.

\medbreak

(iii)

Consider any points $a,b,c,d$ such that $a \apart b$.

\ind Suppose $\seg ab = \seg cd$.

\iind Since $a \apart b$ we have $a \apart c \OR c \apart b$.

\iind Suppose $a \apart c$.

\iiind Then, since $\NOT\, \seg ab \apart \seg cd$, this implies $\NOT(a \apart
d \OR b \apart c)$,

\iiind so $a=d \and b=c$.

\iind This shows that $a \apart c \imp a=d \and b=c$.

\iind Suppose $c \apart b$.

\iiind Then, since $\NOT\, \seg ab \apart \seg cd$, this implies $\NOT(a \apart
c \OR b \apart d)$,

\iiind so $a=c \and b=d$.

\iind This shows that $c \apart b \imp a=c \and b=d$.

\iind Thus $(a=c \and b=d) \OR (a=d \and b=c)$.

\ind This shows that $\seg ab = \seg cd \imp (a=c \and b=d) \OR (a=d \and b=c)$.

\ind Conversely suppose $(a=c \and b=d) \OR (a=d \and b=c)$.

\iind This is equivalent to $\NOT(a \apart c \OR b \apart d) \OR \NOT(a
\apart d \OR b \apart c)$,

\iind which implies $\NOT\, \seg ab \apart \seg cd$,

\iind i.e., $\seg ab = \seg cd$.

\ind This shows that $(a=c \and b=d) \OR (a=d \and b=c) \imp \seg ab = \seg cd$.

This shows that $\forall^\# a,b\ \forall c,d\ (\seg ab = \seg cd \iff (a=c \and
b=d) \OR (a=d \and b=c))$.

\medbreak

(iv)

Consider any points $a,b$.

\ind Suppose $\seg ab \apart \seg ba$.

\iind This means $(a \apart b \OR b \apart a) \AND (a \apart a \OR b
\apart b)$.

\iind But this cannot be true because the second conjunct is false.

\ind This rules out $\seg ab \apart \seg ba$.

\ind Thus $\seg ab = \seg ba$.

This shows that $\forall a,b\ \seg ab = \seg ba$. \qed }

\defn The incidence relations $\in$ and $\out$ between points and line segments
are defined by
$$\eqalign{
c \in \seg ab &\iff \forall P\ (a,b,c \out P \imp c \sim_P a;b) \cr
c \out \seg ab &\iff \exists P\ c \simapart_P a,b
}$$

\theorem 2.39.

\item{(i)} The incidence relations $\in$ and $\out$ between points and line
segments are a conjugate pair.

\item{(ii)} $\forall a,b,c,d\ (c \out \seg ab \imp c \out \seg db \OR d \apart
a)$

\indentedlayout{

\proof

(i) There are three conditions (a)--(c) to check.

(a)

Consider any points $a,b,c$.

\ind Suppose $\NOT\, c \out \seg ab$.

\iind Consider any plane $P$ such that $a,b,c \out P$.

\iiind Then by theorem~2.14(v) $c \sim_P a \OR c \simapart_P a$ and $c \sim_P b
\OR c \simapart_P b$.

\iiind But since $\NOT\, c \out \seg ab$ we can rule out $c \simapart_P a,b$,

\iiind so $c \sim_P a;b$.

\iind This shows that $\forall P\ (a,b,c \out P \imp c \sim_P a;b)$,

\iind i.e., $c \in \seg ab$.

\ind This shows that $\NOT\, c \out \seg ab \imp c \in \seg ab$.

\ind Conversely suppose $c \in \seg ab$ and $c \out \seg ab$.

\iind Since $c \out \seg ab$ choose a plane $P$ such that $c \simapart_P a,b$.

\iind Then $a,b,c \out P$,

\iind so since $c \in \seg ab$ this gives $c \sim_P a;b$,

\iind which is a contradiction.

\ind This shows that $c \in \seg ab \imp \NOT\, c \out \seg ab$.

This shows that $\forall a,b,c\ (\NOT\, c \out \seg ab \iff c \in \seg ab)$.

(b)

Consider any points $a,b,c,d$ such that $c \out \seg ab$.

\ind Choose a plane $P$ such that $c \simapart_P a,b$.

\ind Then $c \out P$, so $c \apart d \OR d \out P$. (1)

\ind Suppose $d \out P$.

\iind From $c \simapart_P a$ we have $c \apart d \OR d \simapart_P a$.

\iind From $c \simapart_P b$ we have $c \apart d \OR d \simapart_P b$.

\iind Hence $c \apart d \OR d \out \seg ab$.

\ind This shows that $d \out P \imp c \apart d \OR d \out \seg ab$,

\ind and hence, by (1), $c \apart d \OR d \out \seg ab$.

This shows that $\forall a,b,c,d\ (c \out \seg ab \imp c \apart d \OR d \out
\seg ab)$.

(c)

Consider any points $a,b,c,d,e$ such that $c \out \seg de$.

\ind Choose a plane $P$ such that $c \simapart_P d,e$.

\ind Then $d \out P$, so $d \apart a \OR a \out P$ and $d \apart b \OR b
\out P$.

\ind Also, $e \out P$, so $e \apart a \OR a \out P$ and $e \apart b \OR b
\out P$.

\ind Hence $d,e \apart a \OR a \out P$ and $d,e \apart b \OR b \out P$,

\ind hence $\seg ab \apart \seg de \OR a \out P$ and $\seg ab \apart \seg de
\OR b \out P$,

\ind hence $\seg ab \apart \seg de \OR a,b \out P$. (1)

\ind Suppose $a,b \out P$.

\iind From $c \simapart_P d$ we have $c \simapart_P a \OR a \apart d$
and $c \simapart_P b \OR b \apart d$.

\iind From $c \simapart_P e$ we have $c \simapart_P a \OR a \apart e$
and $c \simapart_P b \OR b \apart e$.

\iind Hence $c \simapart_P a \OR a \apart d,e$ and $c \simapart_P b \OR b
\apart d,e$,

\iind hence $c \simapart_P a \OR \seg ab \apart \seg de$ and $c \simapart_P b
\OR \seg ab \apart \seg de$,

\iind hence $c \out \seg ab \OR \seg ab \apart \seg de$.

\ind This shows that $a,b \out P \imp c \out \seg ab \OR \seg ab \apart \seg
de$.

\ind and hence, by (1), $c \out \seg ab \OR \seg ab \apart \seg de$.

This shows that $\forall a,b,c,d,e\ (c \out \seg de \imp c \out \seg ab \OR \seg
ab \apart \seg de)$.

This completes the proof that the relations $\in$ and $\out$ between points and
line segments are a conjugate pair.

\medbreak

(ii)

Consider any points $a,b,c,d$ such that $c \out \seg ab$.

\ind Choose a plane $P$ such that $c \simapart_P a,b$.

\ind Thus $a,b,c \out P$.

\ind So $a \apart d \OR d \out P$. (1)

\ind Suppose $d \out P$.

\iind Then by theorem~2.14(v), $d \sim_P a \OR d \simapart_P a$. (2)

\iind Suppose $d \sim_P a$.

\iiind Then $c \simapart_P d$,

\iiind giving $c \out \seg db$.

\iind This shows that $d \sim_P a \imp c \out \seg db$. (3)

\iind By theorem~2.14(iii) $d \simapart_P a \imp d \apart a$. (4)

\iind By (2), (3) and (4), $c \out \seg db \OR d \apart a$.

\ind This shows that $d \out P \imp c \out \seg db \OR d \apart a$. (5)

\ind By (1) and (5), $c \out \seg db \OR d \apart a$.

This shows that $\forall a,b,c,d\ (c \out \seg ab \imp c \out \seg db \OR d
\apart a)$. \qed }

\theorem 2.40. For any points $a,b,c,d$,

\item{(i)} $\forall l\ (a,b \in l \and c \out l \imp c \out \seg ab)$

\item{(ii)} $\B(c,a,b) \imp c \out \seg ab$

\item{(iii)} $a \sim_c b \iff \exists l\ a,b,c \in l \and c \out \seg ab$

\item{(iv)} $c \out \seg ab \imp c \apart a,b$

\item{(v)} $c \out \seg ab \imp \NOT \B(a,c,b)$

\item{(vi)} $c \out \seg aa \iff c \apart a$

\item{(vii)} $a \apart b \and c \out \seg ab \and c \in ab \imp
\B(a,b,c) \OR \B(c,a,b)$

\item{(viii)} $a,b \in \seg ab$

\item{(ix)} $\B(a,c,b) \imp c \in \seg ab$

\item{(x)} $a \apart b \imp
(c \in \seg ab \iff c \in ab \and \NOT \B(a,b,c) \and \NOT \B(c,a,b))$

\item{(xi)} $c \in \seg ab \and c \apart a,b \iff \B(a,c,b)$

\item{(xii)} $c,d\in\seg ab \and c \apart d \imp a \apart b$

\indentedlayout{

\proof

(i)

Consider any line $l$ such that $a,b \in l$ and $c \out l$.

\ind By theorem~2.11 choose points $d,e\from l$ such that $\B(d,a,e)$ and
$\B(d,b,e)$. (1)

\ind Then $\apart\!(c,d,e)$.

\ind By axiom~2.4, choose a point $f$ such that $\B(d,f,c)$ and a point $g$
such that $\B(e,g,c)$. (2)

\ind Now, $l = de$, so $c,d,e$ are contralinear,

\ind so $d \out ce = cg$,

\ind so $g \out dc = fc$, i.e., $c,f,g$ are contralinear. (3)

\ind Choose the plane $Q \equiv cde$.

\ind Then $cd,ce \liesin Q$,

\ind so $c,f,g \in Q$ and $Q=cfg$.

\ind By theorem~1.4(iv) choose a point $h \out Q$,

\ind so $c,f,g,h$ are contraplanar.

\ind Choose a plane $P \equiv fgh$; then $c \out P$.

\ind Since $g \out dc=df$, this shows that $d,f,g$ are contralinear,

\ind and so $Q=dfg$,

\ind so $d,f,g,h$ are contraplanar,

\ind so $d \out P$.

\ind By (3), $f \out cg = eg$,

\ind so $f,e,g$ are contralinear,

\ind so $feg=Q$,

\ind so $f,e,g,h$ are contraplanar,

\ind so $e \out P$.

\ind Since $c,d,e \out P$, whereas $f,g \in P$, by (2) we have $c \simapart_P
d,e$,

\ind so $d \sim_P e$,

\ind so, by theorem~2.14(vi) and (1), $a,b \sim_P d,e$,

\ind so $c \simapart_P a,b$,

\ind so $c \out \seg ab$.

This shows that $\forall l\ (a,b \in l \and c \out l \imp c \out \seg ab)$.

\medbreak

(ii)

Suppose $\B(c,a,b)$.

\ind Then $a \apart b$, so choose the line $l \equiv ab$.

\ind By axiom~2.4 choose a point $d$ such $\B(c,d,a)$,

\ind so by axiom~2.2 $a,b,c,d \in l$.

\ind We have $\B_4(c,d,a,b)$, so $\B(d,a,b)$ and $\B(c,d,b)$.

\ind By axiom~2.1 $a,b,c \apart d$.

\ind By theorem~1.19(i) choose a plane $P$ such that $l \meets_d P$.

\ind Hence $a,b,c \out P$ and $d \in P$,

\ind and so $c \simapart_P a,b$.

\ind Thus $c \out \seg ab$.

This shows that $\B(c,a,b) \imp c \out \seg ab$.

\medbreak

(iii)

Suppose $a \sim_c b$.

\ind Choose a point $d$ such that $\B(c,d,a)$ and $\B(c,d,b)$.

\ind Choose the line $l \equiv ac$.

\ind Then $a,b,c,d \in l$ and $d \apart a,b,c$.

\ind By theorem~1.19(i) choose a plane $P$ such that $P \meets_d l$.

\ind Then $d \in P$ and $a,b,c \out P$,

\ind so $c \simapart_P a,b$,

\ind so $c \out \seg ab$.

This shows that $a \sim_c b \imp \exists l\ a,b,c \in l \and c \out \seg ab$.

Conversely suppose $\exists l\ a,b,c \in l$ and $c \out \seg ab$.

\ind Choose a line $l$ such that $a,b,c \in l$.

\ind Choose a plane $P$ such that $c \simapart_P a,b$.

\ind Choose points $d,e\from P$ such that $\B(c,d,a)$ and $\B(c,e,b)$.

\ind Then $d \in ac = l$ and $e \in bc = l$ but $c,a,b \out P$, so $l \liesout
P$, so $P \meets_d l$,

\ind so $d = e$,

\ind so $a \sim_c b$.

This shows that $\exists l\ a,b,c \in l \and c \out \seg ab \imp a \sim_c b$.

Thus $a \sim_c b \iff \exists l\ a,b,c \in l \and c \out \seg ab$.

\medbreak

(iv)

Suppose that $c \out \seg ab$.

\ind Choose a plane $P$ such that $a,b,c \out P$ and $c \simapart_P a,b$.

\ind By theorem~2.14(iii) $c \apart a,b$.

This shows that $c \out \seg ab \imp c \apart a,b$.

\medbreak

(v)

Suppose $c \out \seg ab$ and $\B(a,c,b)$.

\ind Choose a plane $P$ such that $c \simapart_P a,b$.

\ind Then $a \sim_P b$,

\ind so by theorem~2.14(vi) $c \sim_P a,b$,

\ind which is a contradiction.

This shows that $c \out \seg ab \imp \NOT \B(a,c,b)$.

\medbreak

(vi)

By part~(iv) $c \out \seg aa \imp c \apart a$.

Conversely suppose $c \apart a$.

\ind By theorem~2.23(ii) $a \sim_c a$,

\ind so by part~(iii) $c \out \seg aa$.

This shows that $c \apart a \imp c \out \seg aa$.

\medbreak

(vii)

Suppose $a \apart b$ and $c \out \seg ab$ and $c \in ab$.

\ind By part~(iv) $c \apart a,b$,

\ind so we have $\apart\!(a,b,c)$ and $a,b,c$ collinear,

\ind so by axiom~2.6 $\B(a,b,c) \OR \B(b,c,a) \OR \B(c,a,b)$;

\ind but by part~(v) $\NOT \B(a,c,b)$,

\ind so $\B(a,b,c) \OR \B(c,a,b)$.

This shows that $a \apart b \and c \out \seg ab \and c \in ab \imp \B(a,b,c) \OR
\B(c,a,b)$.

\medbreak

(viii) follows by contraposition from part~(iv).

\medbreak

(ix) is equivalent to part~(v).

\medbreak

(x)

Suppose $a \apart b$.

\ind The contrapositive of part~(i) gives $c \in \seg ab \imp c \in ab$.

\ind The contrapositive of part~(ii) is $c \in \seg ab \imp \NOT\B(c,a,b)$.

\ind Similarly $c \in \seg ba \imp \NOT\B(c,b,a)$,

\ind so by theorem~2.38(iv) and axiom~2.3 $c \in \seg ab \imp \NOT\B(a,b,c)$.

\ind Combining these gives $c \in \seg ab \imp c \in ab \and \NOT \B(a,b,c) \and
\NOT \B(c,a,b)$. (1)

\ind For the converse, part~(vii) says that $c \out \seg ab \and c \in ab \imp
\B(a,b,c) \OR \B(c,a,b)$,

\ind so $c \in ab \and \NOT \B(a,b,c) \and \NOT \B(c,a,b) \imp
c \in \seg ab$. (2)

\ind By (1) and (2), $c \in \seg ab \iff c \in ab \and \NOT \B(a,b,c) \and
\NOT \B(c,a,b)$.

This shows that $a \apart b \imp (c \in \seg ab \iff c \in ab \and \NOT
\B(a,b,c) \and \NOT \B(c,a,b))$.

\medbreak

(xi)

Suppose $c \in \seg ab$ and $c \apart a,b$.

\ind Choose a point $d_1$ such that $\B(c,d_1,a)$ and then a point $d_2$ such
that $\B(d_1,d_2,a)$.

\ind Then $\B_4(c,d_1,d_2,a)$, so $\B(c,d_2,a)$.

\ind Also $d_1 \apart d_2$, so $d_1 \apart b \OR b \apart d_2$.

\ind Choose $d$ as $d_1$ or $d_2$ such that $d \apart b$; thus $\B(c,d,a)$.

\ind Theorem~2.7(ii) says that $\exists^\infty l\ d \in l$, so choose $l$ such
that $d \in l$ and $l \apart da,db$.

\ind By theorem~1.4(i) choose $e\from l$ such that $e \apart d$.

\ind Then $l \meets_d da, db$, so $a,b,c \out l = de$,

\ind so $a,d,e$ and $b,d,e$ are contralinear.

\ind Choose the planes $Q \equiv ade$ and $R \equiv bde$.

\ind Note that $l \liesin Q,R$ and $ad \liesin Q$, so $c \in Q$.

\ind Theorem~2.7(iii) says that $\exists^\infty P\ l \liesin P$, so choose a
plane $P$ such that $l \liesin P$ and $P \apart Q,R$.

\ind Then $P \meets_l Q$, so $a,c \out P$,

\ind and $P \meets_l R$, so $b \out P$.

\ind Since $d \in l \liesin P$ and $\B(c,d,a)$, this means that $c \simapart_P
a$,

\ind so by theorem~2.14(iii) $c \simapart_P b \OR b \simapart_P a$.

\ind If $c \simapart_P b$ then $c \out \seg ab$, contrary to hypothesis,

\ind so in fact $b \simapart_P a$,

\ind so $b \apart a$.

\ind Then by part~(x) $c \in ab \and \NOT \B(a,b,c) \and
\NOT \B(c,a,b)$.

\ind Thus $\apart\!(a,b,c)$ and $a,b,c$ are collinear,

\ind so by axiom~2.6 $\B(a,b,c) \OR \B(b,c,a) \OR \B(c,a,b)$,

\ind so in fact $\B(b,c,a)$,

\ind so by axiom~2.3 $\B(a,c,b)$.

This shows that $c \in \seg ab \and c \apart a,b \imp \B(a,c,b)$. (1)

Conversely, suppose $\B(a,c,b)$.

\ind Then by part~(ix) $c \in \seg ab$

\ind and we also have $c \apart a,b$.

This shows that $\B(a,c,b) \imp c \in \seg ab \and c \apart a,b$. (2)

By (1) and (2), $c \in \seg ab \and c \apart a,b \iff \B(a,c,b)$.

\medbreak

(xii)

Suppose $c,d \in \seg ab$ and $c \apart d$.

\ind Then $c \apart a \OR a \apart d$.~(1)

\ind Suppose $c \apart a$.

\iind Then $c \apart b \OR b \apart a$.~(2)

\iind Suppose $c \apart b$.

\iiind By part~(xi) $\B(a,c,b)$,

\iiind so $a \apart b$.

\iind This shows that $c \apart b \imp a \apart b$.~(3)

\iind By (2) and (3), $a \apart b$.

\ind This shows that $c \apart a \imp a \apart b$.~(4)

\ind Similarly, $a \apart d \imp a \apart b$.~(5)

\ind By (1), (4) and (5), $a \apart b$.

This shows that $c,d \in \seg ab \and c \apart d \imp a \apart b$. \qed }

\theorem 2.41.

\item{(i)} $\forall a,b,c,d,e\ (c \in \seg ab \and \B(d,a,e) \and
\B(d,b,e) \imp \B(d,c,e))$

\item{(ii)} $\forall P\ \forall a,b,c\ (c \in \seg ab \and a \sim_P b \imp c
\sim_P a,b)$

\item{(iii)} $\forall P\ \forall l\liesin P\ \forall a,b,c\ (c \in \seg ab \and
a \sim_{lP} b \imp c \sim_{lP} a,b)$

\item{(iv)} $\forall P\ \forall a,b,c\ (c \in \seg ab \and a,b \in P \imp c \in
P)$

\indentedlayout{

\proof

(i)

Consider any points $a,b,c,d,e$ such that $c \in \seg ab$ and $\B(d,a,e)$ and
$\B(d,b,e)$.

\ind Choose a line $l \equiv de$.

\ind Then $a,b \in l$,

\ind so by theorem~2.40(i) $c \in l$.

\ind Now, since $\B(d,a,e)$ and $\B(d,b,e)$, we have $a \sim_d b$,

\ind so by theorem~2.40(iii) $d \out \seg ab$,

\ind so by theorem~2.39(i) $c \apart d$.

\ind Similarly $c \apart e$,

\ind giving $\apart\!(c,d,e)$,

\ind so by axiom~2.6 $\B(c,d,e) \OR \B(d,c,e) \OR \B(d,e,c)$.~(1)

\ind Suppose $\B(c,d,e)$.

\iind Then, using $\B(d,a,e)$, we have $\B_4(c,d,a,e)$, so $\B(c,d,a)$;

\iind whereas, using $\B(d,b,e)$, we have $\B_4(c,d,b,e)$, so $\B(c,d,b)$.

\iind Thus $a \sim_c b$,

\iind so by theorem~2.40(iii) $c \out \seg ab$,

\iind contrary to hypothesis.

\ind This shows that $\NOT\B(c,d,e)$.~(2)

\ind Suppose $\B(d,e,c)$.

\iind Using $\B(d,a,e)$, we have $\B_4(d,a,e,c)$, so $\B(a,e,c)$;

\iind whereas, using $\B(d,b,e)$, we have $\B_4(d,b,e,c)$, so $\B(b,e,c)$.

\iind Thus $a \sim_c b$,

\iind so by theorem~2.40(iii) $c \out \seg ab$,

\iind contrary to hypothesis.

\ind This shows that $\NOT\B(d,e,c)$.~(3)

\ind By (1), (2) and (3), $\B(d,c,e)$.

This shows that $\forall a,b,c,d,e\ (c \in \seg ab \and \B(d,a,e) \and \B(d,b,e)
\imp \B(d,c,e))$.

\medbreak

(ii)

Consider any plane $P$ and any point $a,b,c$ such that $c \in \seg ab$ and $a
\sim_P b$.

\ind Then $a,b \out P$,

\ind so $a \apart c \OR c \out P$ and $b \apart c \OR c \out P$.~(1)

\ind Suppose $a,b \apart c$.

\iind Then by theorem~2.40(xi) $\B(a,c,b)$,

\iind so, since $a \sim_P b$, by definition $c \out P$.

\ind This shows that $a,b \apart c \imp c \out P$.~(2)

\ind Suppose $c \out P$.

\iind Since $c \in \seg ab$, by definition $c \sim_P a;b$,

\iind but since $a \sim_P b$ this implies $c \sim_P a,b$.

\ind This shows that $c \out P \imp c \sim_P a,b$.~(3)

\ind By (1), (2) and (3), $c \sim_P a,b$.

This shows that $\forall P\ \forall a,b,c\ (c \in \seg ab \and a \sim_P b \imp c
\sim_P a,b)$.

\medbreak

(iii)

Consider any plane $P$, any line $l\liesin P$, and any points $a,b,c$ such that
$c \in \seg ab$ and $a \sim_{lP} b$.

\ind By theorem~2.16(i) choose a plane $Q$ such that $P \meets_l Q$.

\ind By theorem~2.16(ii) $a \sim_Q b$,

\ind so by part~(ii) $c \sim_Q a,b$,

\ind so by theorem~2.16(ii) $c \sim_{lP} a,b$.

This shows that $\forall P\ \forall l\liesin P\ \forall a,b,c\ (c \in \seg ab
\and a \sim_{lP} b \imp c \sim_{lP} a,b)$.

\medbreak

(iv)

Consider any plane $P$ and any points $a,b,c$ such that $c \in \seg ab$ and $a,b
\in P$.

\ind Suppose $a = b$.

\iind By theorem~2.40(vi) $c = a$,

\iind so $c \in P$.

\ind This shows that $a = b \imp c \in P$.

\ind Suppose $a \apart b$.

\iind By theorem~2.40(x) $c \in ab \liesin P$.

\ind This shows that $a \apart b \imp c \in P$.

\ind Hence by theorem~0.1 $c \in P$.

This shows that $\forall P\ \forall a,b,c\ (c \in \seg ab \and a,b \in P \imp c
\in P)$. \qed }

\theorem 2.42. (Assuming lwCPH)

$\forall P,Q\ \forall l\ \forall a,b,c\ (P \meets_a l \and Q \meets_b l \and c
\sim_P b \and c \sim_Q a \and c \out \seg ab \imp c \out l)$

\indentedlayout{

\proof

Consider any planes $P,Q$, any line $l$, and any points $a,b,c$ such that $P
\meets_a l$ and $Q \meets_b l$ and $c \sim_P b$ and $c \sim_Q a$ and $c \out
\seg ab$.

\ind Consider any point $d \from l$.

\iind By theorem~2.15(ii) $c \apart d \OR d \sim_P b$ and $c \apart d \OR d
\sim_Q a$.

\iind Suppose $d \sim_P b$ and $d \sim_Q a$.

\iiind By theorem~2.19(ii) $d \sim_{al} b$ and $d \sim_{bl} a$,

\iiind so $d \sim_a b$ and $d \sim_b a$,

\iiind so by theorem~2.23(x) $\B(a,d,b)$,

\iiind so by theorem~2.40(ix) $d \in \seg ab$,

\iiind so since $c \out \seg ab$ theorem~2.39(i) gives $c \apart d$.

\iind This shows that $d \sim_P b \and d \sim_Q a \imp c \apart d$.

\iind Thus in all cases $c \apart d$.

\ind This shows that $\forall d\from l\ c \apart d$.

\ind So by lwCPH $c \out l$.

This shows that $\forall P,Q\ \forall l\ \forall a,b,c\ (P \meets_a l \and Q
\meets_b l \and c \sim_P b \and c \sim_Q a \and c \out \seg ab \imp c \out l)$.
\qed }

\theorem 2.43. $\forall^\text{cl} a,b,c\ \exists P\ (a \in P \and c
\simapart_P b)$

\indentedlayout{

\proof

Consider any contralinear points $a,b,c$.

\ind Now $b \apart c$,

\ind so choose a point $d$ such that $\B(c,d,b)$.

\ind Then $a \out bc = bd = cd$,

\ind so define a plane $Q \equiv abd$.

\ind Note that $c \in bd \liesin Q$,

\ind and since $a \out cd$ we have $Q = acd$.

\ind By theorem~1.4(iv) choose a point $e \out Q$.

\ind Then since $ad \liesin Q$ we have $e \out ad$,

\ind so define a plane $P \equiv ade$.

\ind Since $e \out Q = abd = acd$ we have $b,c \out ade \equiv P$,

\ind so $c \simapart_P b$.

\ind Thus $\exists P\ (a \in P \and c \simapart_P b)$.

This shows that $\forall^\text{cl} a,b,c\ \exists P\ (a \in P \and c \simapart_P
b)$. \qed }

\theorem 2.44. (Assuming lwCPH for the left-to-right proof)

$\forall a,b,c\ (a \apart b \and c \out \seg ab \iff \exists P\ (a \in P \and c
\simapart_P b) \OR \exists Q\ (b \in Q \and c \simapart_Q a))$

\indentedlayout{

\proof

Consider any points $a,b,c$.

\ind Suppose $a \apart b$ and $c \out \seg ab$.

\iind Define the line $l \equiv ab$.

\iind By theorem~2.19(i) choose planes $P,Q$ such that $P \meets_a l$ and $Q
\meets_b l$.

\iind Then $b \out P$ and $a \out Q$.

\iind By theorem~2.40(iv) $c \apart a,b$,

\iind so $c \out P;l$ and $c \out Q;l$.

\iind If $c \out l$ then by theorem~2.43 $\exists P\ (a \in P \and c
\simapart_P b)$.

\iind Suppose $c \out P,Q$.

\iiind Then $c \sim_P b \OR c \simapart_P b$ and $c \sim_Q a \OR c \simapart_Q
a$.

\iiind If $c \sim_P b$ and $c \sim_Q a$ then by theorem~2.42 (which uses lwCPH)
$c \out l$, so $\exists P\ (a \in P \and c \simapart_P b)$.

\iiind If $c \simapart_P b$ then $\exists P\ (a \in P \and c \simapart_P b)$.

\iiind If $c \simapart_Q a$ then $\exists Q\ (b \in Q \and c \simapart_Q a)$.

\iiind So in all cases $\exists P\ (a \in P \and c \simapart_P b) \OR
\exists Q\ (b \in Q \and c \simapart_Q a)$.

\iind This shows that $c \out P,Q \imp
\exists P\ (a \in P \and c \simapart_P b) \OR
\exists Q\ (b \in Q \and c \simapart_Q a)$.

\iind Thus in all cases $\exists P\ (a \in P \and c \simapart_P b) \OR
\exists Q\ (b \in Q \and c \simapart_Q a)$.

\ind This shows that $a \apart b \and c \out \seg ab \imp
\exists P\ (a \in P \and c \simapart_P b) \OR
\exists Q\ (b \in Q \and c \simapart_Q a)$.

\ind Conversely suppose $\exists P\ (a \in P \and c \simapart_P b)$.

\iind Choose such a plane $P$.

\iind Then $c,b \out P$ and $\apart\!(a,b,c)$.

\iind Since $c \simapart_P b$, choose a point $d \from P$ such that $\B(c,d,b)$.

\iind By theorem~2.22(iii) choose a line $l\liesin P$ such that $a \sim_{lP} d$.

\iind Since $c \apart d$, choose a point $e$ such that $\B(c,e,d)$.

\iind Choose the line $n \equiv bc$.

\iind Then $b,c,d,e \in n$.

\iind Since $b \in n$ but $b \out P$ we have $n \liesout P$,

\iind so $P \meets_d n$.

\iind Then, since $e \in n$ and $e \apart d$, this gives $e \out P$,

\iind so, since $l \liesin P$, $e \out l$.

\iind Hence, by theorem~1.11(i), choose the plane $Q$ such that $e \in Q$ and
$l\liesin Q$.

\iind Since $e \in Q$ but $e \out P$, we have $P \apart Q$,

\iind and, since $l \liesin P,Q$, this gives $P \meets_l Q$,

\iind and hence, since $a \sim_{lP} d$, theorem~2.16(ii) gives $a \sim_Q d$,~(1)

\iind so $a,d \out Q$.

\iind Since $d \in n$ but $d \out Q$ we have $n \liesout Q$,

\iind so $Q \meets_e n$.~(2)

\iind Since $\B(c,d,b)$ and $\B(c,e,d)$, we have $\B_4(c,e,d,b)$, so
$\B(c,e,b)$ and $\B(e,d,b)$,

\iind so $b \apart e$,

\iind hence, since $b,c,d \in n$ but $b,c,d \apart e$, (2) gives $b,c,d \out Q$.

\iind Since $\B(c,e,b)$ we have $b \simapart_Q c$.~(3)

\iind Consider any point $g$ such that $\B(d,g,b)$.

\iiind Then from $\B(c,d,b)$ and $\B(d,g,b)$ we have $\B_4(c,d,g,b)$, so
$\B(c,d,g)$,

\iiind so, with $\B(c,e,d)$, we have $\B_4(c,e,d,g)$, so $\B(e,d,g)$,

\iiind so $g \apart e$.

\iiind Also, $g \in n$,

\iiind so by (2) $g \out Q$.

\iind This shows that $\forall g\ (\B(d,g,b) \imp g \out Q)$,

\iind and hence $d \sim_Q b$,

\iind and hence, by (1), $a \sim_Q d \sim_Q b$.

\iind Thus, by (3), $a,b \simapart_Q c$.

\iind Thus $c \out \seg ab$.

\ind This shows that $\exists P\ (a \in P \and b \simapart_P c) \imp a \apart b
\and c \out \seg ab$.

\ind Similarly $\exists Q\ (b \in Q \and c \simapart_Q a) \imp a \apart b \and
c \out \seg ab$.

This shows that $\forall a,b,c\ (a \apart b \and c \out \seg ab \iff \exists P\
(a \in P \and c \simapart_P b) \OR \exists Q\ (b \in Q \and c \simapart_Q a))$.
\qed }

\theorem 2.45. (Assuming lwCPH)

$\forall a,b,c\ (b \in \seg ac \imp \forall d\ (d \out \seg ac \iff d \out \seg
ab, \seg bc))$

\indentedlayout{

\proof

Consider any points $a,b,c$ such that $b \in \seg ac$.

\ind Consider any point $d$.

\iind Suppose $d \out \seg ac$.

\iiind Choose a plane $P$ such that $d \simapart_P a,c$.

\iiind Then $a \sim_P c$,

\iiind so by theorem~2.41(ii) $b \sim_P a,c$,

\iiind so $d \simapart_P a,b,c$,

\iiind so $d \out \seg ab,\seg bc$.

\iind This shows that $d \out \seg ac \imp d \out \seg ab,\seg bc$.

\iind Conversely suppose $d \out \seg ab,\seg bc$.

\iiind By theorem~2.39(ii) $d \out \seg ac \OR c \apart b$ and
$d \out \seg ac \OR a \apart b$.

\iiind Suppose $c,a \apart b$.

\iiiind By theorem~2.40(xi) $\B(a,b,c)$,

\iiiind so by axiom~2.2 choose a line $l$ such that $a,b,c \in l$.

\iiiind By theorem~2.19(i) choose planes $P,Q,R$ such that $P \meets_a l$ and
$Q \meets_b l$ and $R \meets_c l$.

\iiiind Then $a \out Q,R$ and $b \out P,R$ and $c \out P,Q$,

\iiiind and $b \sim_P c$ and $a \simapart_Q c$ and $a \sim_R b$.

\iiiind By theorem~2.40(iv) $d \apart a,b,c$,

\iiiind so $d \out P;l$ and $d \out Q;l$ and $d \out R;l$.

\iiiind Suppose $d \out P,Q,R$.

\iiiiind Then $d \sim_P b,c \OR d \simapart_P b,c$ and $d \sim_Q a;c$ and $d
\sim_R a,b \OR d \simapart_R a,b$.

\iiiiind If $d \sim_P b$ and $d \sim_Q a$ then by theorem~2.42 $d \out l$.

\iiiiind If $d \sim_Q c$ and $d \sim_R b$ then by theorem~2.42 $d \out l$.

\iiiiind (Note that theorem~2.42 uses lwCPH.)

\iiiiind If $d \simapart_P c$ then by theorem~2.44 $d \out \seg ac$.

\iiiiind If $d \simapart_R a$ then by theorem~2.44 $d \out \seg ac$.

\iiiiind So in all cases $d \out l \OR d \out \seg ac$.

\iiiind This shows that $d \out P,Q,R \imp d \out l \OR d \out \seg ac$.

\iiiind So in all cases $d \out l \OR d \out \seg ac$,

\iiiind so by theorem~2.40(i) $d \out \seg ac$.

\iiind This shows that $c,a \apart b \imp d \out \seg ac$.

\iiind Thus in all cases $d \out \seg ac$.

\iind This shows that $d \out \seg ab,\seg bc \imp d \out \seg ac$.

\ind This shows that $\forall d\ (d \out \seg ac \iff d \out \seg ab,\seg bc)$.

This shows that $\forall a,b,c\ (b \in \seg ac \imp \forall d\ (d \out \seg ac
\iff d \out \seg ab, \seg bc))$. \qed }

\subhead{2.7. Polylines}

\defn A \i{polyline} (or \i{broken line}), $\polyline{a_0a_1\cdots a_n}$, is a
tuple of points $(a_0,a_1, \ldots a_n)$ such that $n \ge 1$, with equality and
apartness relations defined by
$$\eqalign{
\polyline{a_0a_1\cdots a_m} = \polyline{b_0b_1\cdots b_n} &\iff m=n \and
\tbigwedge_{i=0}^n a_i=b_i \cr
\polyline{a_0a_1\cdots a_m} \apart \polyline{b_0b_1\cdots b_n} &\iff m \ne n
\OR (m=n \and \tbigvee_{i=0}^n a_i \apart b_i).
}$$
The \i{vertices} of $\polyline{a_0a_1\cdots a_n}$ are the points $a_0,a_1,\ldots
a_n$.

\f
A polyline $\polyline{a_0a_1\cdots a_n}$ is said to \i{lie in} a plane $P$ iff
$a_0,a_1,\ldots a_n \in P$.

\theorem 2.46. The polylines form a sharp set.

\indentedlayout{

\proof There are four conditions (a)--(d) to check.

(a) For any polyline $\polyline{a_0\cdots a_n}$, it is immediate that
$\polyline{a_0\cdots a_n}=\polyline{a_0\cdots a_n}$.

\smallskip

(b) For any polylines $\polyline{a_0\cdots a_m}$ and $\polyline{b_0\cdots b_n}$,
it is immediate that if $\polyline{a_0\cdots a_m} \apart \polyline{b_0\cdots
b_n}$ then $\polyline{b_0\cdots b_n} \apart \polyline{a_0\cdots a_m}$.

\smallskip

(c)

Consider any polylines $\polyline{a_0\cdots a_m}$, $\polyline{b_0\cdots b_n}$,
$\polyline{c_0\cdots c_p}$ such that $\polyline{a_0\cdots a_m} \apart
\polyline{c_0\cdots c_p}$.

\ind Suppose $m \ne p$.

\iind Then $m \ne n \OR n \ne p$,

\iind so $\polyline{a_0\cdots a_m} \apart \polyline{b_0\cdots b_n} \OR
\polyline{b_0\cdots b_n} \apart \polyline{c_0\cdots c_p}$.

\ind This shows that $m \ne p \imp
\polyline{a_0\cdots a_m} \apart \polyline{b_0\cdots b_n} \OR
\polyline{b_0\cdots b_n} \apart \polyline{c_0\cdots c_p}$.

\ind Suppose $m=p\ne n$.

\iind Then both $\polyline{a_0\cdots a_m} \apart \polyline{b_0\cdots b_n}$ and
$\polyline{b_0\cdots b_n} \apart \polyline{c_0\cdots c_p}$.

\ind This shows that $m=p\ne n \imp
\polyline{a_0\cdots a_m} \apart \polyline{b_0\cdots b_n} \OR
\polyline{b_0\cdots b_n} \apart \polyline{c_0\cdots c_p}$.

\ind Suppose $m=p=n$.

\iind Then choose $i:\set{0,\ldots p}$ such that $a_i \apart c_i$.

\iind Hence $a_i \apart b_i \OR b_i \apart c_i$,

\iind so $\polyline{a_0\cdots a_m} \apart \polyline{b_0\cdots b_n} \OR
\polyline{b_0\cdots b_n} \apart \polyline{c_0\cdots c_p}$.

\ind This shows that $m=p=n \imp
\polyline{a_0\cdots a_m} \apart \polyline{b_0\cdots b_n} \OR
\polyline{b_0\cdots b_n} \apart \polyline{c_0\cdots c_p}$.

\ind Thus in all cases $\polyline{a_0\cdots a_m} \apart \polyline{b_0\cdots b_n}
\OR \polyline{b_0\cdots b_n} \apart \polyline{c_0\cdots c_p}$.

This proves condition~(c).

(d) For any polylines $\polyline{a_0\cdots a_m}$ and $\polyline{b_0\cdots b_n}$,
it is immediate that \newline $\NOT\, \polyline{a_0\cdots a_m} \apart
\polyline{b_0\cdots b_n} \iff \polyline{a_0\cdots a_m} = \polyline{b_0\cdots
b_n}$. \qed }

\defn The incidence relations $\in$ and $\out$ between points and polylines are
defined by
$$\eqalign{
b \out \polyline{a_0\cdots a_n}
&\ \iff\ \tbigwedge_{i=1}^n b \out \seg{a_{i-1}}{a_i} \cr
b \in \polyline{a_0\cdots a_n} &\ \iff\ \NOT\, b \out \polyline{a_0\cdots a_n}
}$$

\theorem 2.47. The relations $\in$ and $\out$ between points and polylines are
a conjugate pair.

\indentedlayout{

\proof There are three conditions (a)--(c) to check.

(a) For any point $b$ and any polyline $\polyline{a_0\cdots a_n}$, the
definition expressly states that \newline $\NOT\, b \out \polyline{a_0\cdots
a_n} \iff b \in \polyline{a_0\cdots a_n}$.

\smallskip

(b)

Consider any points $b,c$ and any polyline $\polyline{a_0\cdots a_n}$ such that
$b \out \polyline{a_0\cdots a_n}$.

\ind Consider any $i:\set{1,\ldots n}$.

\iind Then $b \out \seg{a_{i-1}}{a_i}$,

\iind so by theorem~2.39 $b \apart c \OR c \out \seg{a_{i-1}}{a_i}$.

\ind This shows that $\bigwedge_{i=1}^n (b \apart c \OR c \out
\seg{a_{i-1}}{a_i})$.

\ind Hence $b \apart c \OR \bigwedge_{i=1}^n c \out \seg{a_{i-1}}{a_i}$,

\ind i.e., $b \apart c \OR c \out \polyline{a_0\cdots a_n}$.

This proves condition~(b).

\smallskip

(c)

Consider any point $c$ and any polylines $\polyline{a_0\cdots a_m}$ and
$\polyline{b_0\cdots b_n}$ such that $c \out \polyline{b_0\cdots b_n}$.

\ind Suppose $m=n$.

\iind Consider any $i:\set{1,\ldots m}$.

\iiind Then $c \out \seg{b_{i-1}}{b_i}$,

\iiind so by theorem~2.39 $c \out \seg{a_{i-1}}{a_i} \OR \seg{a_{i-1}}{a_i}
\apart \seg{b_{i-1}}{b_i}$,

\iiind so $c \out \seg{a_{i-1}}{a_i} \OR a_{i-1} \apart b_{i-1} \OR
a_i \apart b_i$,

\iiind so $c \out \seg{a_{i-1}}{a_i} \OR \polyline{a_0\cdots a_m}
\apart \polyline{b_0\cdots b_n}$.

\iind This shows that $\bigwedge_{i=1}^m (c \out \seg{a_{i-1}}{a_i}
\OR \polyline{a_0\cdots a_m} \apart \polyline{b_0\cdots b_n})$,

\iind and so $\bigl(\bigwedge_{i=1}^m c \out \seg{a_{i-1}}{a_i}\bigr) \OR
\polyline{a_0\cdots a_m} \apart \polyline{b_0\cdots b_n}$,

\iind so $c \out \polyline{a_0\cdots a_m} \OR
\polyline{a_0\cdots a_m} \apart \polyline{b_0\cdots b_n}$.

\ind This shows that $m=n \imp c \out \polyline{a_0\cdots a_m} \OR
\polyline{a_0\cdots a_m} \apart \polyline{b_0\cdots b_n}$.

\ind It is immediate that $m \ne n \imp
\polyline{a_0\cdots a_m} \apart \polyline{b_0\cdots b_n}$.

\ind Hence in both cases $c \out \polyline{a_0\cdots a_m} \OR
\polyline{a_0\cdots a_m} \apart \polyline{b_0\cdots b_n}$.

This proves condition~(c). \qed }

\theorem 2.48. For any $n\ge 2$, any polyline $\polyline{a_0\cdots a_n}$, and
any point $b$,

\item{(i)} $b \out \polyline{a_0a_1}$ (as a polyline) $\iff b \out
\seg{a_0}{a_1}$ (as a line segment)

\item{(ii)} $b \in \polyline{a_0\cdots a_n} \and b \out \seg{a_0}{a_1} \imp
b \in \polyline{a_1\cdots a_n}$

\item{(iii)} $b \in \polyline{a_0\cdots a_n} \and b \out \seg{a_{n-1}}{a_n} \imp
b \in \polyline{a_0\cdots a_{n-1}}$

\item{(iv)} $b \out \polyline{a_0\cdots a_n} \imp
b \out \polyline{a_1\cdots a_n} \and b \out \polyline{a_0\cdots a_{n-1}}$

\item{(v)} $b \in \polyline{a_1\cdots a_n} \imp
b \in \polyline{a_0\cdots a_n}$ \ and \ $b \in \polyline{a_0\cdots a_{n-1}} \imp
b \in \polyline{a_0\cdots a_n}$

\indentedlayout{

\proof

(i) is immediate.

\medskip

(ii)

$b \in \polyline{a_0\cdots a_n}$ means $\NOT\, b \out \polyline{a_0\cdots a_n}$,
i.e., $\NOT \bigwedge_{i=1}^n b \out \seg{a_{i-1}}{a_i}$.

Combining this with $b \out \seg{a_0}{a_1}$ gives $\NOT \bigwedge_{i=2}^n b \out
\seg{a_{i-1}}{a_i}$, i.e., $b \in \polyline{a_1\cdots a_n}$.

\medskip

(iii)

Similarly, $b \in \polyline{a_0\cdots a_n}$ means $\NOT\,b \out
\polyline{a_0\cdots a_n}$, i.e., $\NOT \bigwedge_{i=1}^n b \out
\seg{a_{i-1}}{a_i}$.

Combining this with $b \out \seg{a_{n-1}}{a_n}$ gives $\NOT
\bigwedge_{i=1}^{n-1} b \out \seg{a_{i-1}}{a_i}$, i.e., $b \in
\polyline{a_0\cdots a_{n-1}}$.

(iv) follows directly from the definition of $\out$.

(v) follows from (iv) by contraposition. \qed }

\defn A polyline $\polyline{a_0\cdots a_n}$ is \i{simple} iff

\blob $\bigwedge_{i,j=0}^n (0 < |i-j| < n \imp a_i \apart a_j)$,

\blob $\forall b\apart a_0;a_n\ b \out \seg{a_{n-1}}{a_n};\seg{a_0}{a_1}$,

\blob $\forall b\apart a_i\ \bigwedge_{i=1}^{n-1} b \out \seg{a_{i-1}}{a_i};
\seg{a_i}{a_{i+1}}$,

\blob $\bigwedge_{i,j=1}^n (|i-j| \ne 0,1,n-1 \imp \forall b\ b \out
\seg{a_{i-1}}{a_i};\seg{a_{j-1}}{a_j})$.

\theorem 2.49. For any simple polyline $\polyline{a_0\cdots a_n}$,
$$ \forall b\apart a_0,\ldots a_n\ (b \in \polyline{a_0\cdots a_n} \imp
\tbigvee_{i=1}^n b \in \seg{a_{i-1}}{a_i}). $$

\indentedlayout{

\proof

Consider any point $b$.

\ind Define an inductive hypothesis $P_n$ (for any $n\ge 1$):
$$ \forall I_1,\ldots I_n\ \bigl( \NOT \tbigwedge_{i=1}^n b \out I_i \and
\tbigwedge_{i,j=1}^n (i\ne j \imp b \out I_i;I_j)
\imp \tbigvee_{i=1}^n b \in I_i \bigr) $$
\ind where the variables $I_1,\ldots I_n$ range over line segments.

\ind $P_1$ is simply $\forall I_1\ (\NOT\, b \out I_1 \imp b \in I_1)$, which is
true.

\ind Consider any $n\ge 1$ such that $P_n$ holds.

\iind Consider any $I_1,\ldots I_{n+1}$ such that $\NOT\bigwedge_{i=1}^{n+1} b
\out I_i$ and $\bigwedge_{i,j=1}^{n+1} (i\ne j \imp b \out I_i;I_j)$.

\iiind Then $b \out I_n;I_{n+1}$.

\iiind Suppose $b \out I_n$.

\iiiind Choose line segments $J_1,\ldots J_n \equiv I_1,\ldots I_{n-1},I_{n+1}$
respectively.

\iiiind Then $\NOT\bigwedge_{i=1}^n b \out J_i$ and
$\bigwedge_{i,j=1}^n (i\ne j \imp b \out J_i;J_j)$,

\iiiind so, by $P_n$, $\bigvee_{i=1}^n b \in J_i$; choose such an
$i$.

\iiiind Thus $b \in I_i$ (if $i<n$) or $b \in I_{n+1}$ (if $i=n$),

\iiiind so $\bigvee_{i=1}^{n+1} b \in I_i$.

\iiind This shows that $b \out I_n \imp \bigvee_{i=1}^{n+1} b \in
I_i$.

\iiind Suppose $b \out I_{n+1}$.

\iiiind Then $\NOT\bigwedge_{i=1}^n b \out I_i$ and
$\bigwedge_{i,j=1}^n (i\ne j \imp b \out I_i;I_j)$,

\iiiind so by $P_n$ $\bigvee_{i=1}^n b \in I_i$;

\iiiind so $\bigvee_{i=1}^{n+1} b \in I_i$.

\iiind This shows that $b \out I_{n+1} \imp \bigvee_{i=1}^{n+1} b
\in I_i$.

\iiind Hence in both cases $\bigvee_{i=1}^{n+1} b \in I_i$.

\iind This proves $P_{n+1}$.

\ind This shows that $\forall n\ge 1\ (P_n \imp P_{n+1})$.

\ind Hence by induction $\forall n\ge 1\ P_n$.

\ind Suppose $b \apart a_0,\ldots a_n$ and $b \in \polyline{a_0\cdots a_n}$.

\iind Choosing the line segments $I_1,\ldots I_n=\seg{a_0}{a_1},\ldots
\seg{a_{n-1}}{a_n}$ respectively,

\iind since $b \in \polyline{a_0\cdots a_n}$ we have $\NOT\bigwedge_{i=1}^n
b \out I_i$,

\iind and since $\polyline{a_0\cdots a_n}$ is simple and $b \apart a_0,\ldots
a_n$ then $\bigwedge_{i,j=1}^n (i\ne j \imp b \out I_i;I_j)$,

\iind so, by $P_n$, $\bigvee_{i=1}^n b \in I_i$,

\iind i.e., $\bigvee_{i=1}^n b \in \seg{a_{i-1}}{a_i}$.

\ind This shows that $b \apart a_0,\ldots a_n \and b \in \polyline{a_0\cdots
a_n} \imp \bigvee_{i=1}^n b \in \seg{a_{i-1}}{a_i}$.

This shows that $\forall b \apart a_0,\ldots a_n\ (b \in \polyline{a_0\cdots
a_n} \imp \bigvee_{i=1}^n b \in \seg{a_{i-1}}{a_i})$. \qed }

\defn A polyline $\polyline{a_0\cdots a_n}$ is \i{open} iff $a_0 \apart a_n$
and \i{closed} iff $a_0=a_n$.

\theorem 2.50.

\item{(i)} An open polyline $\polyline{a_0\cdots a_n}$ is simple iff

\blob $\apart\!(a_0,\ldots a_n)$,

\blob $\forall b\apart a_i\ \bigwedge_{i=1}^{n-1} b \out
\seg{a_{i-1}}{a_i}; \seg{a_i}{a_{i+1}}$,

\blob $\bigwedge_{i,j=1}^n (|i-j| \ne 0,1 \imp \forall b\ b \out
\seg{a_{i-1}}{a_i};\seg{a_{j-1}}{a_j})$.

\smallskip

\item{(ii)} A closed polyline $\polyline{a_0\cdots a_n}$ is simple iff

\blob $\apart\!(a_1,\ldots a_n)$,

\blob $\forall b\apart a_n\ b \out \seg{a_{n-1}}{a_n};\seg{a_0}{a_1}$,

\blob $\forall b\apart a_i\ \bigwedge_{i=1}^{n-1} b \out
\seg{a_{i-1}}{a_i}; \seg{a_i}{a_{i+1}}$,

\blob $\bigwedge_{i,j=1}^n (|i-j| \ne 0,1,n-1 \imp \forall b\ b \out
\seg{a_{i-1}}{a_i};\seg{a_{j-1}}{a_j})$.

\proof Immediate from the definitions. \qed

\theorem 2.51. If $\polyline{a_0\cdots a_n}$ is a simple polyline (where
$n\ge 2$) then $\polyline{a_1\cdots a_n}$ and $\polyline{a_0\cdots a_{n-1}}$ are
open simple polylines.

\indentedlayout{

\proof

By hypothesis we have

$\bigwedge_{i,j=0}^n (|i-j| < n \imp a_i \apart a_j)$, (1)

$\forall b\apart a_0;a_n\ b \out \seg{a_{n-1}}{a_n};\seg{a_0}{a_1}$, (2)

$\forall b\apart a_i\ \bigwedge_{i=1}^{n-1} b \out \seg{a_{i-1}}{a_i};
\seg{a_i}{a_{i+1}}$, (3)

$\bigwedge_{i,j=1}^n (|i-j| \ne 0,1,n-1 \imp \forall b\ b \out
\seg{a_{i-1}}{a_i};\seg{a_{j-1}}{a_j})$. (4)

By (1), $\apart\!(a_1,\ldots a_n)$,

so $\polyline{a_1\cdots a_n}$ is an open polyline.

By (3), $\forall b\apart a_i\ \bigwedge_{i=2}^{n-1}\ b \out \seg{a_{i-1}}{a_i};
\seg{a_i}{a_{i+1}}$;

by (4), $\bigwedge_{i,j=2}^n (|i-j| \ne 0,1 \imp \forall b\ b \out
\seg{a_{i-1}}{a_i};\seg{a_{j-1}}{a_j})$;

so $\polyline{a_1\cdots a_n}$ is simple.

Similarly $\polyline{a_0\cdots a_{n-1}}$ is an open simple polyline. \qed }

\theorem 2.52. If $\polyline{a_0\cdots a_n}$ is an open simple polyline (where
$n\ge 3$) then
$$ \forall b\ (b \in \polyline{a_0\cdots a_n} \iff b \in \polyline{a_1\cdots
a_n} \OR b \in \polyline{a_0\cdots a_{n-1}}). $$

\indentedlayout{

\proof

Consider any open simple polyline $\polyline{a_0\cdots a_n}$ (where $n\ge 3$),

\ind Consider any point $b$.

\iind Theorem~2.48(v) gives $b \in \polyline{a_1\cdots a_n} \OR
b \in \polyline{a_0\cdots a_{n-1}} \imp b \in \polyline{a_0\cdots a_n}$.

\iind Conversely, suppose $b \in \polyline{a_0\cdots a_n}$.

\iiind Since $\polyline{a_0\cdots a_n}$ is open and simple, $b \out
\seg{a_0}{a_1}; \seg{a_{n-1}}{a_n}$.

\iiind By theorem~2.48(ii) $b \out \seg{a_0}{a_1} \imp
b \in \polyline{a_1\cdots a_n}$.

\iiind By theorem~2.48(iii) $b \out \seg{a_{n-1}}{a_n} \imp
b \in \polyline{a_0\cdots a_{n-1}}$.

\iiind Hence $b \in \polyline{a_1\cdots a_n} \OR b \in \polyline{a_0\cdots
a_{n-1}}$.

\iind This shows that $b \in \polyline{a_0\cdots a_n} \imp
b \in \polyline{a_1\cdots a_n} \OR b \in \polyline{a_0\cdots a_{n-1}}$.

\iind We have shown $b \in \polyline{a_0\cdots a_n} \iff
b \in \polyline{a_1\cdots a_n} \OR b \in \polyline{a_0\cdots a_{n-1}}$.

\ind This shows that $\forall b\ (b \in \polyline{a_0\cdots a_n} \iff
b \in \polyline{a_1\cdots a_n} \OR b \in \polyline{a_0\cdots a_{n-1}})$.

This proves the theorem. \qed }

\theorem 2.53. If $\polyline{a_0\cdots a_n}$ is an open simple polyline
(where $n\ge 3$) then
$$ \forall b\ (b \in \polyline{a_0\cdots a_n} \imp b \in \polyline{a_0a_1a_2}
\OR b \in \polyline{a_1a_2a_3} \OR \cdots \OR b \in
\polyline{a_{n-2}a_{n-1}a_n}). $$

\proof By induction on $n$, using theorem~2.52. \qed

\medbreak\f
I shall represent a closed polyline in the notation $\polyline{a_0a_1\cdots
a_0}$, where the indices are regarded as elements of $\Z_n$, the group of
integers $0,\ldots n-1$ with addition and subtraction modulo $n$.

\theorem 2.54. For any closed polyline $\polyline{a_0a_1\cdots a_0}$,
and any $i:\Z_n$,

\item{(i)} $\forall b\ (b \out \polyline{a_0a_1\cdots a_0} \iff
b \out \polyline{a_ia_{i+1}\cdots a_na_1\cdots a_{i-1}a_i})$,

\item{(ii)} $\forall b\ (b \in \polyline{a_0a_1\cdots a_0} \iff
b \in \polyline{a_ia_{i+1}\cdots a_na_1\cdots a_{i-1}a_i})$.

\indentedlayout{

\proof

(i) For any $b$, $b \out \polyline{a_0a_1\cdots a_0} \iff \forall i:\Z_n\ b \out
\seg{a_{i-1}}{a_i} \iff b \out \polyline{a_ia_{i+1}\cdots a_na_1\cdots a_i}$.

(ii) follows from (i) by contraposition. \qed }

\theorem 2.55. If $\polyline{a_0a_1\cdots a_0}$ is a closed simple polyline then
$$\eqalign{
\forall i,j:\Z_n\ \bigl( &i-j \ne 0,1,-1 \imp
\cr
&\forall b\ (b \in
\polyline{a_0a_1\cdots a_0}
\iff b \in \polyline{a_ia_{i+1}\cdots a_{i-1}} \OR b \in
\polyline{a_ja_{j+1}\cdots a_{j-1}}) \bigr).
}$$

\indentedlayout{

\proof

Consider any $i,j:\Z_n$ such that $i-j \ne 0,1,-1$.

\ind Consider any point $b$.

\iind Suppose $b \in \polyline{a_0a_1\cdots a_0}$.

\iiind By theorem~2.50(ii) $b \out \seg{a_{i-1}}{a_i}; \seg{a_{j-1}}{a_j}$.

\iiind Suppose $b \out \seg{a_{i-1}}{a_i}$.

\iiiind By theorem~2.54(ii) $b \in \polyline{a_{i-1}a_i\cdots a_{i-1}}$,

\iiiind so by theorem~2.48(ii) $b \in \polyline{a_ia_{i+1}\cdots a_{i-1}}$.

\iiind This shows that $b \out \seg{a_{i-1}}{a_i} \imp
b \in \polyline{a_ia_{i+1}\cdots a_{i-1}}$.

\iiind Suppose $b \out \seg{a_{j-1}}{a_j}$.

\iiiind By theorem~2.54(ii) $b \in \polyline{a_{j-1}a_j\cdots a_{j-1}}$,

\iiiind and so by theorem~2.48(ii) $b \in \polyline{a_ja_{j+1}\cdots a_{j-1}}$.

\iiind This shows that $b \out \seg{a_{j-1}}{a_j} \imp
b \in \polyline{a_ja_{j+1}\cdots a_{j-1}}$.

\iiind So $b \in \polyline{a_ia_{i+1}\cdots a_{i-1}} \OR
b \in \polyline{a_ja_{j+1}\cdots a_{j-1}}$.

\iind This shows that $b \in \polyline{a_0a_1\cdots a_0} \imp
b \in \polyline{a_ia_{i+1}\cdots a_{i-1}} \OR b \in \polyline{a_ja_{j+1}\cdots
a_{j-1}}$.

\iind Conversely, suppose $b \in \polyline{a_ia_{i+1}\cdots a_{i-1}}$.

\iiind Then by theorem~2.48(v) $b \in \polyline{a_{i-1}a_ia_{i+1}\cdots
a_{i-1}}$,

\iiind so by theorem~2.54(ii) $b \in \polyline{a_0a_1\cdots a_0}$.

\iind This shows that $b \in \polyline{a_ia_{i+1}\cdots a_{i-1}} \imp
b \in \polyline{a_0a_1\cdots a_0}$.

\iind Also, suppose $b \in \polyline{a_ja_{j+1}\cdots a_{j-1}}$.

\iiind Then by theorem~2.48(v) $b \in \polyline{a_ja_{j+1}\cdots a_{j-1}a_j}$,

\iiind so by theorem~2.54(ii) $b \in \polyline{a_0a_1\cdots a_0}$.

\iind This shows that $b \in \polyline{a_ja_{j+1}\cdots a_{j-1}} \imp
b \in \polyline{a_0a_1\cdots a_0}$.

\iind Thus $b \in \polyline{a_0a_1\cdots a_0} \iff
b \in \polyline{a_ia_{i+1}\cdots a_{i-1}} \OR b \in \polyline{a_ja_{j+1}\cdots
a_{j-1}}$.

\ind This shows that $\forall b\ (b \in \polyline{a_0a_1\cdots a_0} \iff
b \in \polyline{a_ia_{i+1}\cdots a_{i-1}} \OR b \in \polyline{a_ja_{j+1}\cdots
a_{j-1}})$.

This proves the theorem. \qed }

\defn A \i{triangle} $\triangle abc$ is a closed polyline $\polyline{abca}$.

\theorem 2.56.

\item{(i)} For any contralinear points $a,b,c$, the triangle $\triangle abc$ is
simple.

\item{(ii)} (Assuming lwCPH) For any simple triangle $\triangle abc$, the
points $a,b,c$ are contralinear.

\indentedlayout{

\proof

(i)

Consider any contralinear points $a,b,c$.

\ind We have $\apart\!(a,b,c)$,

\ind Consider any point $d \apart b$.

\iind Now $a \out bc$, so $ab \apart bc$, so $ab \meets_b bc$,

\iind and so $d \out ab;bc$,

\iind so by theorem~2.40(i) $d \out \seg ab;\seg bc$.

\ind This shows that $\forall d\apart b\ d \out \seg ab;\seg bc$.

\ind By cyclic permutation, $\forall d\apart c\ d \out \seg bc;\seg ca$ and
$\forall d\apart a\ b \out \seg ca;\seg ab$.

\ind Thus $\triangle abc$ is simple.

This shows that, for any contralinear $a,b,c$, $\triangle abc$ is simple.

\medbreak

(ii)

Consider any simple triangle $\triangle abc$.

\ind Then by theorem~2.50 $\apart\!(a,b,c)$ and
$\forall d\ (d \apart b \imp d \out \seg ab;\,\seg bc)$.

\ind Thus $a \out \seg ab;\,\seg bc$,

\ind so in fact $a \out \seg bc$.

\ind Similarly $b \out \seg ca$ and $c \out \seg ab$.

\ind Choose a plane $P$ such that $a \simapart_P b,c$.

\ind Then $b \sim_P c$,

\ind so by theorem~2.26(i) $\forall d\from bc\ (\B(d,b,c) \OR \B(b,c,d) \OR d
\sim_P b,c)$.~(1)

\ind Consider any point $d\from bc$.

\iind Suppose $\B(d,b,c)$.

\iiind Since $b \out \seg ca$, choose a plane $Q$ such that $b \simapart_Q c,a$,

\iiind so $a,b,c \out Q$ and $a \sim_Q c$.

\iiind Choose a point $e\from Q$ such that $\B(b,e,c)$.

\iiind Then $\B_4(d,b,e,c)$, so $\B(d,e,c)$. (2)

\iiind Also, since $c \out Q$, we have $bc \liesout Q$,

\iiind so, since $e \in bc,Q$, this gives $bc \meets_e Q$,

\iiind hence, since $d \in bc$ and $d \apart e$, this gives $d \out Q$,

\iiind so by (2) $d \simapart_Q c$,

\iiind so $d \simapart_Q a$,

\iiind so $d \apart a$.

\iind This shows that $\B(d,b,c) \imp d \apart a$.~(3)

\iind Similarly (swapping $b$ and $c$) $\B(b,c,d) \imp d \apart a$.~(4)

\iind Suppose $d \sim_P b,c$.

\iiind Then $d \simapart_P a$,

\iiind so $d \apart a$.

\iind This shows that $d \sim_P b,c \imp d \apart a$.~(5)

\iind By (1), (3), (4) and (5), $d \apart a$.

\ind This shows that $\forall d\from bc\ d \apart a$,

\ind so by the lwCPH $a \out bc$,

\ind so $a,b,c$ are contralinear.

This shows that, for any simple triangle $\triangle abc$, the points $a,b,c$ are
contralinear. \qed }

\defn For any simple triangle $T \equiv \triangle abc$ lying in a plane $P$, and
any point $d$,

\blob $d$ is an \i{interior point} of $T$ in $P$, $d \in \int_P T$, iff $d
\sim_{ab,P} c \and d \sim_{bc,P} a \and d \sim_{ca,P} b$;

\blob $d$ is an \i{exterior point} of $T$ in $P$, $d \in \ext_P T$, iff $d
\simapart_{ab,P} c \OR d \simapart_{bc,P} a \OR d \simapart_{ca,P} b$.

\medskip\f
(Note that, in these expressions, \ic{$\int_P T$} and \ic{$\ext_P T$} have no
separate meaning: \ic{$\in \int_P$} and \ic{$\in \ext_P$} should be thought of
as binary relation symbols between points and triangles.)

\theorem 2.57. (Assuming lwCPH) For any simple triangle $T$ lying in a plane
$P$,
$$ \forall d\from P\ (d \out T \imp d \in \int_P T \OR d \in \ext_P T). $$

\indentedlayout{

\proof

Consider any plane $P$ and any simple triangle $T \equiv \triangle{abc}$ lying
in $P$.

\ind Consider any point $d \from P$ such that $d \out T$.

\iind Then $d \out \seg ab,\, \seg bc,\, \seg ca$,

\iind so by theorem~2.40(iv) $d \apart a,b,c$.

\iind By theorem~2.56(ii) (using lwCPH), $a,b,c$ are contralinear.

\iind so $ab \meets_b bc$ and $bc \meets_c ca$ and $ca \meets_a ab$,

\iind so $d \out ab; bc$. (1)

\iind Suppose $d \out ab$.

\iiind By theorem~2.17(v) $d \sim_{ab,P} c \OR d \simapart_{ab,P} c$.
(2)

\iiind If $d \simapart_{ab,P} c$ then $d \in \ext_P T$. (3)

\iiind Suppose $d \sim_{ab,P} c$.

\iiiind As in (1), we have $d \out bc;ca$. (4)

\iiiind Suppose $d \out bc$.

\iiiiind By theorem~2.17(v) $d \sim_{bc,P} a \OR d \simapart_{bc,P}
a$. (5)

\iiiiind If $d \simapart_{bc,P} a$ then $d \in \ext_P T$. (6)

\iiiiind Suppose $d \sim_{bc,P} a$.

\iiiiiind By theorem~2.16(i) choose a plane $Q$ such that $P \meets_{ab} Q$
and a plane $R$ such that $P \meets_{bc} R$.

\iiiiiind By theorem~2.16(ii) $d \sim_Q c$ and $d \sim_R a$.

\iiiiiind Since $ab \meets_a ca$ theorem~2.36(i) gives $Q \meets_a ca$,

\iiiiiind and likewise since $bc \meets_c ca$ theorem~2.36(i) gives $R \meets_c
ca$,

\iiiiiind so by theorem~2.42 (which uses lwCPH) $d \out ca$,

\iiiiiind so by theorem~2.17(v) $d \sim_{ca,P} b \OR d \simapart_{ca,P} b$,

\iiiiiind so $d \in \int_P T \OR d \in \ext_P T$, respectively.

\iiiiind This shows that $d \sim_{bc,P} a \imp d \in \int_P T \OR d \in
\ext_P T$,

\iiiiind and hence, using (5) and (6), $d \in \int_P T \OR d \in \ext_P T$.

\iiiind This shows that $d \out bc \imp d \in \int_P T \OR d \in \ext_P T$.

\iiiind Similarly (swapping $a$ and $b$) $d \out ca \imp d \in \int_P T
\OR d \in \ext_P T$.

\iiiind Hence, using (4), $d \in \int_P T \OR d \in \ext_P T$.

\iiind This shows that $d \sim_{ab,P} c \imp d \in \int_P T \OR d \in
\ext_P T$,

\iiind and hence, using (2) and (3), $d \in \int_P T \OR d \in \ext_P T$.

\iind This shows that $d \out ab \imp d \in \int_P T \OR d \in \ext_P T$.

\iind Similarly (swapping $a$ and $c$) $d \out bc \imp d \in \int_P T \OR
d \in \ext_P T$.

\iind Hence, using (1), $d \in \int_P T \OR d \in \ext_P T$.

\ind This shows that $\forall d \from P\ (d \out T \imp d \in \int_P T \OR d \in
\ext_P T)$.

This proves the theorem. \qed }

\theorem 2.58. For any simple triangle $T$ lying in a plane $P$,

\item{(i)} $\forall d\ (d \in \int_P T \imp d \out T)$,

\item{(ii)} $\forall d\ (d \in \ext_P T \imp d \out T)$, (assuming lwCPH)

\item{(iii)} $\forall d\ \NOT(d \in \int_P T \and d \in \ext_P T)$,

\item{(iv)} $\forall d\from \int_P T\ \forall e\from P\ (d \apart e \OR e \in
\int_P T)$,

\item{(v)} $\forall d\from \ext_P T\ \forall e\from P\ (d \apart e \OR e \in
\ext_P T)$,

\item{(vi)} $\forall^\# d,e\from P\ (e \in \int_P T \imp \exists f\ (\B(d,e,f)
\and f \in \int_P T))$,

\item{(vii)} $\forall^\# d,e\from P\ (e \in \ext_P T \imp \exists f\ (\B(d,e,f)
\and f \in \ext_P T))$,

\indentedlayout{

\proof

Consider any plane $P$ and simple triangle $T \equiv \triangle abc$ lying in
$P$.

\ind (i)

\ind Consider any point $d$ such that $d \in \int_P T$.

\iind Then $d \sim_{ab,P} c \and d \sim_{bc,P} a \and d
\sim_{ca,P} b$,

\iind so $d \in P$ and $d \out ab,\, bc,\, ca$,

\iind so by theorem~2.40(i) $d \out \seg ab,\, \seg bc,\, \seg ca$,

\iind so $d \out T$.

\ind This shows that $\forall d\ (d \in \int_P T \imp d \out T)$.

\medbreak

\ind (ii)

\ind Consider any point $d$ such that $d \in \ext_P T$.

\iind Thus $d \simapart_{ab,P} c \OR d \simapart_{bc,P} a \OR d
\simapart_{ca,P} b$.

\iind Suppose $d \simapart_{ab,P} c$.

\iiind Then $d \in P$ and $d,c \out ab$.

\iiind By theorem~2.16(i) choose a plane $Q$ such that $P \meets_{ab} Q$,

\iiind giving $d,c \out Q$ and $d \simapart_Q c$.

\iiind Since $d \out ab$, theorem~2.40(i) gives $d \out \seg ab$.

\iiind Since $a \in Q$ and $d \simapart_Q c$, theorem~2.44 gives
$d \out \seg ca$.

\iiind Similarly, since $b \in Q$ and $d \simapart_Q c$, theorem~2.44 gives
$d \out \seg bc$.

\iiind Thus $d \out T$.

\iind This shows that $d \simapart_{ab,P} c \imp d \out T$.

\iind Similarly, $d \simapart_{bc,P} a \imp d \out T$
and $d \simapart_{ca,P} b \imp d \out T$.

\iind So in all three cases $d \out T$.

\ind This shows that $\forall d\ (d \in \ext_P T \imp d \out T)$.

\medbreak

\ind (iii)

\ind Consider any point $d$ such that $d \from \int_P T$ and $d \from \ext_P T$.

\iind Then $d \sim_{ab,P} c \and d \sim_{bc,P} a \and d \sim_{ca,P} b$
and $d \simapart_{ab,P} c \OR d \simapart_{bc,P} a \OR d \simapart_{ca,P} b$,

\iind which is a contradiction.

\ind This shows that $\forall d\ \NOT(d \in \int_P T \and d \in \ext_P T)$.

\medbreak

\ind (iv)

\ind Consider any points $d\from \int_P T$ and $e\from P$.

\iind Then $d \sim_{ab,P} c$ and $d \sim_{bc,P} a$ and $d
\sim_{ca,P} b$,

\iind so $d \in P$,

\iind and by theorem~2.18(ii) $d \apart e \OR e \sim_{ab,P} c$ and
$d \apart e \OR e \sim_{bc,P} a$ and $d \apart e \OR e \sim_{ca,P} b$,

\iind so $d \apart e \OR e \in \int_P T$.

\ind This shows that $\forall d\from \int_P T\ \forall e\from P\ (d \apart e \OR
e \in \int_P T)$.

\medbreak

\ind (v)

\ind Consider any points $d\from \ext_P T$ and $e\from P$.

\iind Then $d \simapart_{ab,P} c \OR d \simapart_{bc,P} a \OR d
\simapart_{ca,P} b$,

\iind so $d \in P$, and by theorem~2.18(i) $d \apart e \OR e \simapart_{ab,P} c
\OR e \simapart_{bc,P} a \OR e \simapart_{ca,P} b$,

\iind so $d \apart e \OR e \in \ext_P T$.

\ind This shows that $\forall d\from \ext_P T\ \forall e\from P\ (d \apart e \OR
e \in \ext_P T)$.

\medbreak

\ind (vi)

\ind Consider any separate points $d,e\from P$ such that $e \in \int_P T$.

\iind Then $e \sim_{ab,P} c$ and $e \sim_{bc,P} a$ and $e \sim_{ca,P} b$,

\iind and $e \out ab,bc,ca$,

\iind so by theorem~2.17(xi) choose a point $f_1$ such that $\B(d,e,f_1)$ and $e
\sim_{ab,P} f_1$,

\iind and choose a point $f_2$ such that $\B(d,e,f_2)$ and $e
\sim_{bc,P} f_2$,

\iind and choose a point $f_3$ such that $\B(d,e,f_3)$ and $e
\sim_{ca,P} f_3$.

\iind Then $f_1 \sim_e f_2$, so choose a point $f_4$ such that $\B(e,f_4,f_1)$
and $\B(e,f_4,f_2)$.

\iind Thus $\B_4(d,e,f_4,f_1)$, so $\B(d,e,f_4)$,

\iind and by theorem~2.17(vi) $f_4 \sim_{ab,P} e,f_1$ and $f_4 \sim_{bc,P}
e,f_2$.

\iind Moreover $f_4 \sim_e f_3$, so choose a point $f$ such that $\B(e,f,f_4)$
and $\B(e,f,f_3)$.

\iind Then $\B_4(d,e,f,f_4)$, so $\B(d,e,f)$,

\iind and by theorem~2.17(vi) $f \sim_{ab,P} e,f_4 \sim_{ab,P} c$
and $f \sim_{bc,P} e,f_4 \sim_{bc,P} a$ and $f \sim_{ca,P} e,f_3 \sim_{ca,P} b$,

\iind so $f \in \int_P T$.

\iind Thus $\exists f\ (\B(d,e,f) \and f \in \int_P T)$.

\ind This shows that $\forall^\# d,e\from P\ (e \in \int_P T \imp \exists f\
(\B(d,e,f) \and f \in \int_P T))$.

\medbreak

\ind (vii)

\ind Consider any separate points $d,e\from P$ such that $e \in \ext_P T$.

\iind Then $e \simapart_{ab,P} c \OR e \simapart_{bc,P} a \OR e
\simapart_{ca,P} b$.

\iind Suppose $e \simapart_{ab,P} c$.

\iiind Then $e \out ab$,

\iiind so by theorem~2.17(xi) choose a point $f$ such that $\B(d,e,f)$ and $e
\sim_{ab,P} f$.

\iiind Thus $f \sim_{ab,P} e \simapart_{ab,P} c$,

\iiind so $f \in \ext_P T$,

\iiind so $\exists f\ (\B(d,e,f) \and f \in \ext_P T)$.

\iind This shows that $e \simapart_{ab,P} c \imp \exists f\ (\B(d,e,f) \and f
\in \ext_P T)$.

\iind Similarly $e \simapart_{bc,P} a \imp \exists f\ (\B(d,e,f) \and f \in
\ext_P T)$ and $e \simapart_{ca,P} b \imp \exists f\ (\B(d,e,f) \and f \in
\ext_P T)$.

\iind So in all three cases $\exists f\ (\B(d,e,f) \and f \in \ext_P T)$.

\ind This shows that $\forall^\# d,e\from P\ (e \in \ext_P T \imp \exists f\
(\B(d,e,f) \and f \in \ext_P T))$.

\medskip

This proves the theorem. \qed }

\theorem 2.59. For any contralinear points $a,b,c$ in a plane $P$, forming a
triangle $T \equiv \triangle abc$,

\item{(i)} $\forall d,e\from \int_P T\ \forall f\from\seg de\ f \in \int_P T$

\item{(ii)} $\forall d\from\int_P T\ \forall e\from\ext_P T\ \exists f_1,f_2\
(\B(d,f_1,e) \and \B(d,f_2,e) \and \NOT(f_1,f_2 \out T))$

\item{(iii)} $\forall d,e\from P\ (\forall f\from\seg de\ f \out T \imp (d \in
\int_P T \iff e \in \int_P T) \and (d \in \ext_P T \iff e \in \ext_P T))$
(assuming lwCPH)

\item{(iv)} $\forall d,e,f\ (d \in \int_P T \and \B(d,e,f) \and e \in \ext_P
T \imp f \in \ext_P T)$

\item{(v)} $\forall d,e,f\from P\ (d \in \int_P T \and \B(d,e,f) \imp
e \in \int_P T \OR f \in \ext_P T)$

\item{(vi)} $\forall d\from\int_P T\ \forall e\from P\ \forall^\#
f,g\from\seg de\ f;g \out T$

\item{(vii)} $\forall d\ (d \sim_{bc,P} a \and d \sim_{ca,P} b \imp \exists e\
(d \sim_c e \and \B(a,e,b)))$

\item{(viii)} $\forall d\ (d \sim_{bc,P} a \and d \sim_{ca,P} b \imp
\exists f\ (\B(c,d,f) \and f \simapart_{ab,P} c))$

\item{(ix)} $\forall d\from\int_P T\ \exists e\ (\B(c,d,e) \and \B(a,e,b))$

\item{(x)} $\forall d\from\int_P T\ \forall e\ (e \sim_{dc,P} a \and
e \sim_{da,P} b \imp e \sim_{db,P} a)$

\item{(xi)} $\forall d\from\int_P T\ \forall l\liesin P\ (d \in l \imp \exists
e\from l\ \B(a,e,b) \OR \exists e\from l\ \B(b,e,c) \OR \exists e\from l\
\B(c,e,a))$

\item{(xii)} $\forall d\from P\ (d \sim_{ab,P} c \OR d \sim_{bc,P} a \OR d
\sim_{ca,P} b)$

\medskip\f
(Note that part~(ii) is the closest I have been able to get to
$$ \forall d\from\int_P T\ \forall e\from\ext_P T\ \exists f\ (\B(d,f,e) \and
f \in T), $$
which I think requires the completeness axiom.)

\indentedlayout{

\proof

Consider any plane $P$, any contralinear points $a,b,c\from P$, and the triangle
$T \equiv \triangle abc$.

\ind (i)

\ind Consider any points $d,e\from \int_P T$ and any point $f\from\seg de$.

\iind Then $d,e \sim_{ab,P} c$ and $d,e \sim_{bc,P} a$ and $d,e
\sim_{ca,P} b$,

\iind so $d,e \in P$ and by theorem~2.41(iv) $f \in P$,

\iind and by theorem~2.41(iii) $f \sim_{ab,P} d,e \sim_{ab,P} c$ and
$f \sim_{bc,P} d,e \sim_{bc,P} a$ and $f \sim_{ca,P} d,e \sim_{ca,P} b$.

\iind Thus $f \in \int_P T$.

\ind This shows that $\forall d,e\from \int_P T\ \forall f\from\seg de\ f \in
\int_P T$.

\medskip

\ind (ii)

\ind Consider any points $d\from \int_P T$ and $e\from \ext_P T$.

\iind Denote the desired conclusion, $\exists f_1,f_2\ (\B(d,f_1,e) \and
\B(d,f_2,e) \and \NOT (f_1,f_2 \out T))$, by \ic{$\CONC$}.

\iind Now $d \sim_{ab,P} c \and d \sim_{bc,P} a \and d \sim_{ca,P} b$
and $e \simapart_{ab,P} c \OR e \simapart_{bc,P} a \OR e \simapart_{ca,P} b$.

\iind So $d,e\in P$.

\iind Suppose $e \simapart_{ab,P} c$.

\iiind Now, $d \out ab$, so $a \out bd$, so $ab \apart bd$.

\iiind Also $d \out bc$, so $bd \apart bc$, and $e \apart b$, so
$e \out bd;bc$,

\iiind so $e \sim_{bd,P} a \OR e \simapart_{bd,P} a \OR e \sim_{bc,P} a \OR e
\simapart_{bc,P} a$.~(1)

\iiind Also $d \sim_{ab,P} c \simapart_{ab,P} e$,

\iiind so choose $f\from ab$ such that $\B(d,f,e)$.

\iiind By theorem~2.23(ix) $f \sim_a b \OR f \sim_b a$.

\iiind Suppose $f \sim_a b$.

\iiiind Suppose $f \sim_b a$.

\iiiiind Then by theorem~2.23(x) $\B(a,f,b)$,

\iiiiind so by theorem~2.40(ix) $f \in \seg ab$,

\iiiiind so $f \in T$,

\iiiiind so (taking $f_1,f_2 \equiv f$)
$\exists f_1,f_2\ (\B(d,f_1,e) \and \B(d,f_2,e) \and \NOT (f_1,f_2 \out T))$,

\iiiiind i.e., $\CONC$.

\iiiind This shows that $f \sim_b a \imp \CONC$.~(2)

\iiiind Consider any point $g\from bc$ such that $\B(d,g,f)$.

\iiiiind By theorem~2.17(vii) $g \sim_{ab,P} d \sim_{ab,P} c$,

\iiiiind so since $ab \apart bc$ theorem~2.23(vi) gives $g \sim_b c$.

\iiiiind On the other hand, since $f \sim_a b$ and $ab \apart ca$,
theorem~2.23(vi) gives $f \sim_{ca,P} b \sim_{ca,P} d$,

\iiiiind and then since $\B(d,g,f)$ theorem~2.17(vi) gives $g \sim_{ca,P} d
\sim_{ca,P} b$,

\iiiiind so since $ca \apart bc$ theorem~2.23(vi) gives $g \sim_c b$.

\iiiiind Thus by theorem~2.23(x) $\B(b,g,c)$,

\iiiiind so by theorem~2.40(ix) $g \in \seg bc$,

\iiiiind so $g \in T$.

\iiiind This shows that $\forall g\from bc\ (\B(d,g,f) \imp g \in T)$.~(3)

\iiiind Suppose $e \sim_{bd,P} a$.

\iiiiind Then $e \out bd$, so since $\B(d,f,e)$ theorem~2.17(vii) gives $f
\sim_{bd,P} e \sim_{bd,P} a$,

\iiiiind so since $ab \apart bd$ theorem~2.23(vi) gives $f \sim_b a$,

\iiiiind so by (2) we have $\CONC$.

\iiiind This shows that $e \sim_{bd,P} a \imp \CONC$.

\iiiind Suppose $e \simapart_{bd,P} a$.

\iiiiind Then $e \out bd$, so since $\B(d,f,e)$ theorem~2.17(vii) gives $f
\sim_{bd,P} e \simapart_{bd,P} a$,

\iiiiind and $ab \meets_b bd,bc$,

\iiiiind so by theorem~2.17(xiii) $\B(f,b,a)$ and so
$f \simapart_{bc,P} a \sim_{bc,P} d$,

\iiiiind so choose a point $g\from bc$ such that $\B(d,g,f)$.

\iiiiind Then by (3) $g \in T$;

\iiiiind and, from $\B(d,g,f)$ and $\B(d,f,e)$ we have
$\B_4(d,g,f,e)$, so $\B(d,g,e)$.

\iiiiind Thus (taking $f_1,f_2\equiv g$) $\exists f_1,f_2\ (\B(d,f_1,e) \and
\B(d,f_2,e) \and \NOT (f_1,f_2 \out T))$,

\iiiiind i.e., $\CONC$.

\iiiind This shows that $e \simapart_{bd,P} a \imp \CONC$.

\iiiind Suppose $e \sim_{bc,P} a$.

\iiiiind Then $e \sim_{bc,P} a \sim_{bc,P} d$,

\iiiiind so since $\B(d,f,e)$ theorem~2.17(vi) gives $f \sim_{bc,P}
e \sim_{bc,P} a$,

\iiiiind so since $bc \apart ab$ theorem~2.23(vi) gives $f \sim_b a$,

\iiiiind so by (2) we have $\CONC$.

\iiiind This shows that $e \sim_{bc,P} a \imp \CONC$.

\iiiind Suppose $e \simapart_{bc,P} a$.

\iiiiind Then $d \sim_{bc,P} a \simapart_{bc,P} e$,

\iiiiind so choose a point $g \in bc$ such that $\B(d,g,e)$.

\iiiiind Suppose $f \out T$.

\iiiiiind Then $f \out \seg ab$,

\iiiiiind so by theorem~2.40(vii) $\B(a,b,f) \OR \B(f,a,b)$.

\iiiiiind But by hypothesis $f \sim_a b$, so $\B(a,b,f)$,

\iiiiiind so since $bc \apart ab$ theorem~2.17(xiii) gives
$d \sim_{bc,P} a \simapart_{bc,P} f$,

\iiiiiind and $d \out bc$, so $bc \meets_g de$, so by theorem~2.17(xiii)
$\B(d,g,f)$,

\iiiiiind so by (3) $g \in T$.

\iiiiind This shows that $\NOT(f,g \out T)$.

\iiiiind Thus $\exists f_1,f_2\ (\B(d,f_1,e) \and \B(d,f_2,e) \and \NOT(f_1,f_2
\out T))$, i.e., $\CONC$.

\iiiind This shows that $e \simapart_{ab,P} c \imp \CONC$.

\iiiind Thus in all four cases (see (1)) $\CONC$ holds.

\iiind This shows that $f \sim_a b \imp \CONC$.

\iiind Similarly we show $f \sim_b a \imp \CONC$.

\iiind So in both cases $\CONC$ holds.

\iind This shows that $e \simapart_{ab,P} c \imp \CONC$.

\iind Similarly we show $e \simapart_{bc,P} a \imp \CONC$ and $e
\simapart_{ca,P} b \imp \CONC$.

\iind Thus in all three cases $\CONC$ holds.

\ind This shows that $\forall d\from\int_P T\ \forall e\from\ext_P T\
\exists f_1,f_2\ (\B(d,f_1,e) \and \B(d,f_2,e) \and
\NOT(f_1,f_2 \out T))$.

\medbreak

\ind (iii)

\ind Consider any points $d,e\from P$ such that $\forall f\from\seg de\ f \out
T$.

\iind By theorem~2.40(viii) $d,e \in \seg de$, so $d,e \out T$,

\iind so by theorem~2.57 (using the lwCPH) $d \in \int_P T \OR d \in
\ext_P T$ and $e \in \int_P T \OR e \in \ext_P T$.

\iind Suppose $d \in \int_P T$ and $e \in \ext_P T$.

\iiind By part~(ii) choose points $f_1,f_2$ such that $\B(d,f_1,e)$ and
$\B(d,f_2,e)$ and $\NOT(f_1,f_2 \out T)$.

\iiind By theorem~2.40(ix) $f_1,f_2 \in \seg de$,

\iiind so by hypothesis this implies $f_1,f_2 \out T$.

\iiind This is a contradiction.

\iind This rules out $d \in \int_P T \and e \in \ext_P T$.

\iind Similarly we rule out $d \in \ext_P T \and e \in \int_P T$.

\iind Hence $d \in \int_P T \iff e \in \int_P T$ and $d \in \ext_P T \iff e \in
\ext_P T$.

\ind This shows that $\forall d,e\from P\ (\forall f\from\seg de\ f \out T \imp
(d \in \int_P T \iff e \in \int_P T) \and (d \in \ext_P T \iff e \in \ext_P
T))$.

\medbreak

\ind (iv)

\ind Consider any points $d,e,f$ such that $d \in \int_P T$ and $\B(d,e,f)$
and $e \in \ext_P T$.

\iind Then $d \sim_{ab,P} c \and d \sim_{bc,P} a \and d \sim_{ca,P} b$
and $e \simapart_{ab,P} c \OR e \simapart_{bc,P} a \OR e \simapart_{ca,P} b$.

\iind So $d,e \in P$, so $f \in P$,

\iind Suppose $e \simapart_{ab,P} c$.

\iiind Then $e \simapart_{ab,P} c \sim_{ab,P} d$,

\iiind so since $\B(d,e,f)$ theorem~2.17(ix) gives $f \simapart_{ab,P} d
\sim_{ab,P} c$.

\iind This shows that $e \simapart_{ab,P} c \imp f \simapart_{ab,P} c$.

\iind Similarly $e \simapart_{bc,P} a \imp f \simapart_{bc,P} a$
and $e \simapart_{ca,P} b \imp f \simapart_{ca,P} b$.

\iind Hence $f \simapart_{ab,P} c \OR f \simapart_{bc,P} a \OR f
\simapart_{ca,P} b$,

\iind i.e., $f \in \ext_P T$.

\ind This shows that $\forall d,e,f\ (d \in \int_P T \and \B(d,e,f) \and e \in
\ext_P T \imp f \in \ext_P T)$.

\medbreak

\ind (v)

\ind Consider any points $d,e,f\in P$ such that $d \in \int_P T$ and
$\B(d,e,f)$.

\iind Then $d \sim_{ab,P} c$,

\iind so $d \out ab$,

\iind so $de \apart ab$,

\iind so since $e \apart f$ and $e,f \in de$ axiom~1.3 gives $e;f \out ab$,

\iind so $e \out ab \OR d \sim_{ab,P} f \OR d \simapart_{ab,P} f$.

\iind If $d \sim_{ab,P} f$ then by definition, since $\B(d,e,f)$, this means
that $e \out ab$.

\iind Also, if $d \simapart_{ab,P} f$ then $f \simapart_{ab,P} d \sim_{ab,P}
c$, so $f \in \ext_P T$.

\iind Thus in all cases $e \out ab \OR f \in \ext_P T$.

\iind Similarly $e \out bc \OR f \in \ext_P T$
and $e \out ca \OR f \in \ext_P T$.

\iind Suppose $e \out ab,bc,ca$.

\iiind Then $e \sim_{ab,P} c \OR e \simapart_{ab,P} c$
and $e \sim_{bc,P} a \OR e \simapart_{bc,P} a$ and $e \sim_{ca,P} b \OR e
\simapart_{ca,P} b$,

\iiind so $e \in \int_P T \OR e \in \ext_P T$,

\iiind so by part~(iv) $e \in \int_P T \OR f \in \ext_P T$.

\iind This shows that $e \out ab,bc,ca \imp e \in \int_P T \OR f \in \ext_P T$.

\iind Thus in all cases $e \in \int_P T \OR f \in \ext_P T$.

\ind This shows that $\forall d,e,f\from P\ (d \in \int_P T \and \B(d,e,f) \imp
e \in \int_P T \OR f \in \ext_P T)$.

\medbreak

\ind (vi)

\ind Consider any points $d\from \int_P T$ and $e \from P$, and any separate
points $f,g\from\seg de$.

\iind By theorem~2.40(xii) $d \apart e$,

\iind so define the line $l \equiv de$.

\iind Now $d \in P$, so by theorem~2.40(i) $f,g \in l \liesin P$.

\iind Since $d \in \int_P T$ theorem~2.58(iv) gives $d \apart f \OR f \in \int_P
T$ and $d \apart g \OR g \in \int_P T$.

\iind Suppose $d \apart f,g$.

\iiind By axiom~2.6 $\B(d,f,g) \OR \B(g,d,f) \OR \B(f,g,d)$.

\iiind Suppose $\B(g,d,f)$.

\iiiind Then by theorem~2.1(v) $\B(g,d,e) \OR \B(e,d,f)$,

\iiiind so by theorem~2.40(ii) $g;f \out \seg de$,

\iiiind contrary to hypothesis.

\iiind This rules out $\B(g,d,f)$.

\iiind If $\B(d,f,g)$ then by part~(v) $f \in \int_P T \OR g \in \ext_P T$,
so by theorem~2.58(i,ii) $f;g \out T$.

\iiind If $\B(f,g,d)$ then by part~(v) $g \in \int_P T \OR f \in \ext_P T$,
so by theorem~2.58(i,ii) $g;f \out T$.

\iiind Thus in both cases $f;g \out T$.

\iind This shows that $d \apart f,g \imp f;g \out T$.

\iind If $f \in \int_P T$ or $g \in \int_P T$ then by theorem~2.58(i) $f;g \out
T$.

\iind Thus in all cases $f;g \out T$.

\ind This shows that $\forall d\from \int_P T\ \forall e\from P\ \forall^\#
f,g\from\seg de\ f;g \out T$.

\medbreak

\ind (vii)

\ind Consider any point $d$ such that $d \sim_{bc,P} a$ and $d \sim_{ca,P} b$.

\iind Then $d \in P$,

\iind and $d \out bc$ so $cd \apart bc$.

\iind By theorem~2.24(ii) $a \simapart_{cd,P} b$,

\iind so choose a point $e \from cd$ such that $\B(a,e,b)$.

\iind Then $e \in P$.

\iind Since $\B(a,e,b)$ and $a \out bc$ and $b \in bc$, theorem~2.17(vii)
gives $d \sim_{bc,P} a \sim_{bc,P} e$,

\iind so by theorem~2.23(vi) $d \sim_c e$.

\iind Thus $\exists e\ (d \sim_c e \and \B(a,e,b))$.

\ind This shows that $\forall d\ (d \sim_{bc,P} a \and d \sim_{ca,P} b \imp
\exists e\ (d \sim_c e \and \B(a,e,b)))$.

\medbreak

\ind (viii)

\ind Consider any point $d$ such that $d$ such that $d \sim_{bc,P} a$ and $d
\sim_{ca,P} b$.

\iind By part~(vii) choose a point $e$ such that $d \sim_c e$ and $\B(a,e,b)$.

\iind Since $d \sim_c e$ choose a point $f$ such that $\B(c,d,f)$ and
$\B(c,e,f)$.

\iind Then $d \in P$ and $e \in ab \liesin P$ and $f \in cd \liesin P$.

\iind Also $e \in ab$ and $c \out ab=ae$, so $a \out ce = ef$, so $f \out
ae=ab$.

\iind Hence $f \simapart_{ab,P} c$.

\iind Thus $\exists f\ (\B(c,d,f) \and f \simapart_{ab,P} c)$.

\ind This shows that $\forall d\ (d \sim_{bc,P} a \and d \sim_{ca,P} b \imp
\exists f\ (\B(c,d,f) \and f \simapart_{ab,P} c))$.

\medbreak

\ind (ix)

\ind Consider any point $d \in \int_P T$.

\iind Then $d \sim_{ab,P} c$ and $d \sim_{bc,P} a$ and $d \sim_{ca,P} b$,

\iind so by part~(vii) choose a point $e$ such that $d \sim_c e$ and
$\B(a,e,b)$.

\iind Then $d \in P$ and $e \in ab \liesin P$.

\iind Since $d,c \out ab$ we have $cd \apart ab$;

\iind and, since $e \in ab,cd$ and $c,d \in cd$ and $d \sim_{ab,P} c$,
theorem~2.23(vi) gives $d \sim_e c$.

\iind Hence by theorem~2.23(x) $\B(c,d,e)$.

\iind Thus $\exists e\ (\B(c,d,e) \and \B(a,e,b))$.

\ind This shows that $\forall d\from\int_P T\ \exists e\ (\B(c,d,e) \and
\B(a,e,b))$.

\medbreak

\ind (x)

\ind Consider any point $d \from \int_P T$ and any point $e$ such that
$e \sim_{dc,P} a$ and $e \sim_{da,P} b$.

\iind Then $d,e \in P$.

\iind Since $d \sim_{ab,P} c$ and $d \sim_{ca,P} b$, theorem~2.24(ii) gives
$b \simapart_{da,P} c$.

\iind By part~(ix) choose a point $c^*$ such that $\B(c,d,c^*)$ and
$\B(a,c^*,b)$.

\iind Then $c^* \in cd \liesin P$.

\iind Also $d \out ca$, so $c \out da$, and $a \out cd=dc^*$, so $c^* \out da$,

\iind giving $c \simapart_{da,P} c^*$.

\iind Combining the above gives
$e \sim_{da,P} b \simapart_{da,P} c \simapart_{da,P} c^*$, i.e., $e \sim_{da,P}
c^*$.

\iind Also $dc = dc^*$, so $e \sim_{dc^*,P} a$.

\iind Applying theorem~2.24(ii) to the previous two lines gives
$c^* \simapart_{de,P} a$,

\iind so since $\B(a,c^*,b)$ theorem~2.17(ix) gives $b \simapart_{de,P} a$.

\iind We are given that $e \sim_{da,P} b$,

\iind so by theorem~2.24(ii) $e \sim_{db,P} a$.

\ind This shows that $\forall d\from\int_P T\ \forall e\ (e \sim_{dc,P} a \and
e \sim_{da,P} b \imp e \sim_{db,P} a)$.

\medbreak

\ind (xi)

\ind Consider any point $d\from \int_P T$ and any line $l\liesin P$ such that
$d \in l$.

\iind Then $d \sim_{ab,P} c$ and $d \sim_{bc,P} a$ and $d \sim_{ca,P} b$,

\iind so $d \out ab,bc,ca$,

\iind so $a \out db$ and $b \out dc$ and $c \out da$,

\iind so $\apart\!(da,db,dc)$,

\iind so $l \apart da,db \OR l \apart db,dc \OR l \apart dc,da$.

\iind Suppose $l \apart da,db$.

\iiind Choose a point $f_1\from l$ such that $f_1 \apart d$,

\iiind and choose a point $f_2$ such that $\B(f_1,d,f_2)$,

\iiind giving $f_2 \in l$.

\iiind Now $l \meets_d da$ and $l \meets_d db$,

\iiind so $f_1,f_2 \out da,db$,

\iiind so $f_1 \simapart_{da,P} f_2$,

\iiind so $f_1;f_2 \sim_{da,P} b$.

\iiind Choose a point $f$ as $f_1$ or $f_2$ such that $f \sim_{da,P} b$.

\iiind Then $f \in l$ and $f \apart d$ and $f \out db$,

\iiind so $f \sim_{db,P} a \OR f \simapart_{db,P} a$.

\iiind Suppose $f \sim_{db,P} a$.

\iiiind By part~(vii) choose a point $e$ such that $f \sim_d e$ and
$\B(a,e,b)$.

\iiiind Then $e \in df = l$.

\iiiind Thus $\exists e\from l\ \B(a,e,b)$.

\iiind This shows that $f \sim_{db,P} a \imp \exists e\from l\ \B(a,e,b)$.

\iiind Suppose $f \simapart_{db,P} a$.

\iiiind Since $d \sim_{ab,P} c$ and $d \sim_{bc,P} a$, theorem~2.24(ii) gives
$a \simapart_{db,P} c$.

\iiiind Thus $f \simapart_{db,P} a \simapart_{db,P} c$, i.e.,
$f \sim_{db,P} c$.

\iiiind Then, using $f \sim_{da,P} b$, part~(x) gives $f \sim_{dc,P} b$,

\iiiind so by part~(vii) choose a point $e$ such that $f \sim_d e$ and
$\B(b,e,c)$.

\iiiind Then $e \in df = l$.

\iiiind Thus $\exists e\from l\ \B(b,e,c)$.

\iiind This shows that $f \simapart_{db,P} a \imp \exists e\from l\ \B(b,e,c)$.

\iiind Thus we have $\exists e\from l\ \B(a,e,b) \OR
\exists e\from l\ \B(b,e,c)$.

\iind This shows that $l \apart da,db \imp \exists e\from l\ \B(a,e,b) \OR
\exists e\from l\ \B(b,e,c)$.

\iind Similarly $l \apart db,dc \imp \exists e\from l\ \B(b,e,c) \OR
\exists e\from l\ \B(c,e,a)$

\iind and $l \apart dc,da \imp \exists e\from l\ \B(c,e,a) \OR
\exists e\from l\ \B(a,e,b)$.

\iind Thus in all cases ${\exists e\from l\ \B(a,e,b)} \OR {\exists e\from l\
\B(b,e,c)} \OR {\exists e\from l\ \B(c,e,a)}$.

\ind This shows that $\forall d\from\int_P T\ \forall l\liesin P\ (d \in l \imp
{\exists e\from l\ \B(a,e,b)} \OR {\exists e\from l\ \B(b,e,c)} \OR {\exists
e\from l\ \B(c,e,a)})$.

\medbreak

\ind (xii)

\ind Consider any point $d\from P$.

\iind Since $\apart\!(a,b,c)$ we have $d \apart a,b \OR d \apart b,c \OR d
\apart c,a$.

\iind Also $ab \meets_b bc$ and $bc \meets_c ca$ and $ca \meets_a ab$,

\iind so $d \out ab;bc;ca$.

\iind Suppose $d \out ab$.

\iiind Then $d \sim_{ab,P} c \OR d \simapart_{ab,P} c$.

\iiind Suppose $d \simapart_{ab,P} c$.

\iiiind Then $d \apart c$, so $d \out bc;ca$.

\iiiind Suppose $d \out bc$.

\iiiiind Then $d \sim_{bc,P} a \OR d \simapart_{bc,P} a$.

\iiiiind Suppose $d \simapart_{bc,P} a$.

\iiiiiind Then $d \apart b$,

\iiiiiind so choose a point $e$ such that $\B(d,b,e)$.

\iiiiiind Since $d \out ab,bc$ we have $a,c \out bd = be$, so $e \out ab,bc$,

\iiiiiind so $e \simapart_{ab,P} d \simapart_{ab,P} c$ and
$e \simapart_{bc,P} d \simapart_{bc,P} a$,

\iiiiiind so by part~(vii) choose a point $f$ such that $e \sim_b f$ and
$\B(a,f,c)$.

\iiiiiind Then $e,f \in bd$ and $f \sim_{b,bd} e \simapart_{b,bd} d$,

\iiiiiind i.e., $\B(f,b,d)$,

\iiiiiind so, since $f \in ca$ and $b \out ca$, theorem~2.17(vii) gives $d
\sim_{ca,P} b$.

\iiiiind This shows that $d \simapart_{bc,P} a \imp d \sim_{ca,P} b$.

\iiiiind Thus $d \sim_{bc,P} a \OR d \sim_{ca,P} b$.

\iiiind This shows that $d \out bc \imp d \sim_{bc,P} a \OR d \sim_{ca,P} b$.

\iiiind Similarly (swapping $a$ and $b$) $d \out ca \imp d \sim_{ca,P} b \OR
d \sim_{bc,P} a$.

\iiiind So in both cases $d \sim_{bc,P} a \OR d \sim_{ca,P} b$.

\iiind This shows that $d \simapart_{ab,P} c \imp
d \sim_{bc,P} a \OR d \sim_{ca,P} b$.

\iiind Thus $d \sim_{ab,P} c \OR d \sim_{bc,P} a \OR d \sim_{ca,P} b$.

\iind This shows that $d \out ab \imp
d \sim_{ab,P} c \OR d \sim_{bc,P} a \OR d \sim_{ca,P} b$.

\iind The same conclusion follows from $d \out bc$ and from $d \out ca$.

\iind Thus in all cases $d \sim_{ab,P} c \OR d \sim_{bc,P} a \OR d \sim_{ca,P}
b$.

\ind This shows that $\forall d\from P\ (d \sim_{ab,P} c \OR d \sim_{bc,P} a \OR
d \sim_{ca,P} b)$.

\smallskip

This proves the theorem. \qed }

\theorem 2.60. For any contralinear points $a,b,c$ in a plane $P$, forming a
triangle $T \equiv \triangle abc$,

$\forall^\# d,e\from P\ \exists f\ (\B(d,e,f) \and f \in \ext_P T)$.

\indentedlayout{

\def\claim#1#2{\under{Claim #1: #2.}}

\proof

Consider any plane $P$, any contralinear points $a,b,c\from P$, and the triangle
$T \equiv \triangle abc$.

\ind Denote the desired conclusion, $\exists f\ (\B(d,e,f) \and f \in \ext_P
T)$, by \ic{$\CONC$}.

\smallskip

\ind \claim 1{$\forall d\from\int_P T\ \forall e\from P\ (d \apart e
\imp \CONC)$}

\ind Consider any point $d \from \int_P T$.

\iind Then $d \sim_{ab,P} c$ and $d \sim_{bc,P} a$ and $d \sim_{ca,P} b$,

\iind so by theorem~2.24(ii) $a \simapart_{db,P} c$ and $b \simapart_{dc,P} a$
and $c \simapart_{da,P} b$.

\iind Also $d \out ab,bc,ca$,

\iind so $b \out da,dc$ and $c \out db,da$ and $a \out dc,db$,

\iind so $\apart\!(da,db,dc)$.

\iind Consider any point $e \from P$ such that $d \apart e$.

\iiind By theorem~0.3 $de \apart da,db \OR de \apart db,dc \OR de \apart dc,da$,

\iiind i.e., $e \out da,db \OR e \out db,dc \OR e \out dc,da$.

\iiind Suppose $e \out da,db$.

\iiiind Then $e \sim_{da,P} b \OR e \sim_{da,P} c$ and $e \sim_{db,P} a \OR e
\sim_{db,P} c$.

\iiiind Suppose $e \sim_{da,P} b$ and $e \sim_{db,P} a$.

\iiiiind By theorem~2.59(viii) choose a point $f$ such that
$\B(d,e,f)$ and $f \simapart_{ab,P} d$.

\iiiiind Then $f \simapart_{ab,P} d \sim_{ab,P} c$,

\iiiiind so $f \in \ext_P T$.

\iiiiind Thus $\exists f\ (\B(d,e,f) \and f \in \ext_P T)$, i.e., $\CONC$.

\iiiind This shows that $e \sim_{da,P} b \and e \sim_{db,P} a \imp \CONC$.~(1)

\iiiind Suppose $e \sim_{da,P} b$ and $e \sim_{db,P} c$.

\iiiiind By theorem~2.59(x) $e \sim_{dc,P} b$,

\iiiiind so by theorem~2.59(viii) choose a point $f$ such that $\B(d,e,f)$
and $f \simapart_{bc,P} d$.

\iiiiind Then $f \simapart_{bc,P} d \sim_{bc,P} a$,

\iiiiind so $f \in \ext_P T$.

\iiiiind Thus $\exists f\ (\B(d,e,f) \and f \in \ext_P T)$, i.e., $\CONC$.

\iiiind This shows that $e \sim_{da,P} b \and e \sim_{db,P} c \imp \CONC$.~(2)

\iiiind Suppose $e \sim_{da,P} c$ and $e \sim_{db,P} a$.

\iiiiind By theorem~2.59(x) $e \sim_{dc,P} a$,

\iiiiind so by theorem~2.59(viii) choose a point $f$ such that $\B(d,e,f)$
and $f \simapart_{ca,P} d$.

\iiiiind Then $f \simapart_{ca,P} d \sim_{ca,P} b$,

\iiiiind so $f \in \ext_P T$.

\iiiiind Thus $\exists f\ (\B(d,e,f) \and f \in \ext_P T)$, i.e., $\CONC$.

\iiiind This shows that $e \sim_{da,P} c \and e \sim_{db,P} a \imp \CONC$.~(3)

\iiiind Suppose $e \sim_{da,P} c$ and $e \sim_{db,P} c$.

\iiiiind Choose a point $c'$ such that $\B(a,c,c')$.

\iiiiind Then $c' \in ca \liesin P$.

\iiiiind Since $a \in da$ and $c \out da$ theorem~2.17(vii) gives
$c' \sim_{da,P} c \simapart_{da,P} b$.

\iiiiind Since $a \simapart_{db,P} c$ theorem~2.17(ix) gives $a
\simapart_{db,P} c,c'$.

\iiiiind From the previous two lines theorem~2.24(iii) gives
$a \simapart_{dc',P} b$.

\iiiiind Also $e \sim_{da,P} c \sim_{da,P} c'$.

\iiiiind Since $d \out ca = cc'$, we have $c' \out dc$, so $dc \apart dc'$,
i.e., $dc \meets_d dc'$,

\iiiiind so $e \out dc;dc'$.

\iiiiind Since $a \simapart_{dc,P} b$ and $a \simapart_{dc',P} b$ this implies
$e \sim_{dc,P} a \OR e \sim_{dc,P} b \OR e \sim_{dc',P} a \OR e \sim_{dc',P} b$.

\iiiiind Suppose $e \sim_{dc,P} a$.

\iiiiiind By theorem~2.59(viii) choose a point $f$ such that $\B(d,e,f)$ and $f
\simapart_{ca,P} d$.

\iiiiiind Then $f \simapart_{ca,P} d \sim_{ca,P} b$,

\iiiiiind so $f \in \ext_P T$.

\iiiiiind Thus $\exists f\ (\B(d,e,f) \and f \in \ext_P T)$, i.e., $\CONC$.

\iiiiind This shows that $e \sim_{dc,P} a \imp \CONC$.

\iiiiind Suppose $e \sim_{dc,P} b$.

\iiiiiind By theorem~2.59(viii) choose a point $f$ such that $\B(d,e,f)$ and $f
\simapart_{bc,P} d$.

\iiiiiind Then $f \simapart_{bc,P} d \sim_{bc,P} b$,

\iiiiiind so $f \in \ext_P T$.

\iiiiiind Thus $\exists f\ (\B(d,e,f) \and f \in \ext_P T)$, i.e., $\CONC$.

\iiiiind This shows that $e \sim_{dc,P} b \imp \CONC$.

\iiiiind Suppose $e \sim_{dc',P} a$.

\iiiiiind By theorem~2.59(viii) choose a point $f$ such that $\B(d,e,f)$ and $f
\simapart_{c'a,P} d$.

\iiiiiind Since $c'a = ca$ this gives $f \simapart_{ca,P} d \sim_{ca,P} b$,

\iiiiiind so $f \in \ext_P T$.

\iiiiiind Thus $\exists f\ (\B(d,e,f) \and f \in \ext_P T)$, i.e., $\CONC$.

\iiiiind This shows that $e \sim_{dc',P} a \imp \CONC$.

\iiiiind Suppose $e \sim_{dc',P} b$.

\iiiiiind Since $\B(a,c,c')$ and $c \out dc'$ theorem~2.17(vii) gives $a
\sim_{dc',P} c$.

\iiiiiind Hence $e \sim_{dc',P} b \simapart_{dc',P} a \sim_{dc',P} c$.

\iiiiiind Recall that $e \sim_{db,P} c \sim_{db,P} c'$,

\iiiiiind so by theorem~2.24(iv) $e \sim_{dc,P} c'$.

\iiiiiind Since $\B(a,c,c')$ and $a,c' \out dc$ we have $c' \simapart_{dc,P}
a$.

\iiiiiind Thus $e \sim_{dc,P} c' \simapart_{dc,P} a \simapart_{dc,P} b$,
i.e., $e \sim_{dc,P} b$,

\iiiiiind so by theorem~2.59(viii) choose a point $f$ such that
$\B(d,e,f)$ and $f \simapart_{bc,P} d$.

\iiiiiind Then $f \simapart_{bc,P} d \sim_{bc,P} a$,

\iiiiiind so $f \in \ext_P T$.

\iiiiiind Thus $\exists f\ (\B(d,e,f) \and f \in \ext_P T)$, i.e., $\CONC$.

\iiiiind This shows that $e \sim_{dc',P} b \imp \CONC$.

\iiiiind Thus in all four cases $\CONC$ holds.

\iiiind This shows that $e \sim_{da,P} c \and e \sim_{db,P} c \imp \CONC$.~(4)

\iiiind From (1), (2), (3) and (4), $\CONC$ holds.

\iiind This shows that $e \out da,db \imp \CONC$.

\iiind Similarly $e \out db,dc \imp \CONC$ and $e \out dc,da \imp \CONC$.

\iiind So in all three cases $\CONC$ holds.

\iind This shows that $\forall e\from P\ (d \apart e \imp \CONC)$.

\ind This shows that $\forall d\from\int_P T\ \forall e\from P\ (d \apart e
\imp \CONC)$.

\ind This proves claim~1.

\medskip

\ind Now consider any separate points $d,e \from P$.

\iind Define the line $l \equiv de$.

\iind Since $a,b,c$ are contrapositive, $\apart\!(ab,bc,ca)$,

\iind so by theorem~0.3 $l \apart ab,bc \OR l \apart bc,ca \OR l \apart
ca,ab$.

\iind Suppose $l \apart ab,bc$.

\iiind We have $ca \meets ab,bc$,

\iiind so by theorem~2.33(v) $ca \apart l \OR l \meets ab$ and $ca \apart l \OR
l \meets bc$.

\iiind Suppose $ca \apart l$.

\iiiind By theorem~2.4(i) choose points $g_1,g_2,g_3,g_4$ such that $(d,e,
g_1,g_2,g_3,g_4)$ is an ordered sextuple.

\iiiind Then $g_1,g_2,g_3,g_4 \in l$ and $\B(d,e,g_1)$ and $\B(d,e,g_2)$ and
$\B(d,e,g_3)$ and $\B(d,e,g_4)$ and by theorem~2.3(ii)
$\apart\!(g_1,g_2,g_3,g_4)$.

\iiiind By theorem~2.8(i) $\exists^\# i,j,k:\set{1,2,3,4}\ g_i,g_j,g_k \out
ab$,

\iiiind and so $\exists^\# i,j:\set{1,2,3,4}\ g_i,g_j \out ab,bc$,

\iiiind and so $\exists i:\set{1,2,3,4}\ g_i \out ab,bc,ca$.

\iiiind Thus we obtain a point $g$ such that $\B(d,e,g)$ and $g \out ab,bc,ca$.

\iiiind Then $g \sim_{ab,P} c \OR g \simapart_{ab,P} c$ and
$g \sim_{bc,P} a \OR g \simapart_{bc,P} a$ and $g \sim_{ca,P} b \OR g
\simapart_{ca,P} b$,

\iiiind so $g \in \int_P T \OR g \in \ext_P T$.

\iiiind Suppose $g \in \int_P T$.

\iiiiind Choose a point $h$ such that $\B(e,g,h)$.

\iiiiind By claim~1 choose a point $f$ such that $\B(g,h,f)$ and $f \in
\ext_P T$.

\iiiiind Then $\B_4(d,e,g,h)$ and $\B_4(e,g,h,f)$,

\iiiiind so $\B(d,e,h)$ and $\B(e,h,f)$,

\iiiiind so $\B_4(d,e,h,f)$,

\iiiiind so $\B(d,e,f)$.

\iiiiind Thus $\exists f\ (\B(d,e,f) \and f \in \ext_P T)$, i.e., $\CONC$.

\iiiind This shows that $g \in \int_P T \imp \CONC$.

\iiiind Suppose $g \in \ext_P T$.

\iiiiind By theorem~2.58(vii) choose a point $f$ such that $\B(e,g,f)$ and $f
\in \ext_P T$.

\iiiiind Then $\B_4(d,e,g,f)$, so $\B(d,e,f)$.

\iiiiind Thus $\exists f\ (\B(d,e,f) \and f \in \ext_P T)$, i.e., $\CONC$.

\iiiind This shows that $g \in \ext_P T \imp \CONC$.

\iiiind Thus in both cases $\CONC$ holds.

\iiind This shows that $ca \apart l \imp \CONC$.~(2)

\iiind Suppose $l \meets ab,bc$.

\iiiind Choose the points $g,h$ such that $l \meets_g ab$ and $l \meets_h bc$.

\iiiind Since $a \apart b$ theorem~2.23(ix) gives $g \sim_a b \OR g \sim_b
a$.

\iiiind Since $c \apart b$ theorem~2.23(ix) gives $h \sim_c b \OR h \sim_b
c$.

\iiiind Suppose $g \sim_a b$.

\iiiiind Then $a \apart g$, so $a \out l$, so $ca \apart l$,

\iiiiind so by (2) $\CONC$ holds.

\iiiind This shows that $g \sim_a b \imp \CONC$.

\iiiind Suppose $h \sim_c b$.

\iiiiind Then $c \apart h$, so $c \out l$, so $ca \apart l$,

\iiiiind so by (2) $\CONC$ holds.

\iiiind This shows that $h \sim_c b \imp \CONC$.

\iiiind Suppose $g \sim_b a$ and $h \sim_b c$.

\iiiiind Then $g \apart b$, so, since $ab \meets_b bc$, $g \out bc$, so $g
\apart h$.

\iiiiind Since $d,e,g,h \in l$, by theorem~2.11 choose points $f_1,f_2 \from l$
such that $\B(f_1,d,f_2)$ and $\B(f_1,e,f_2)$ and $\B(f_1,g,f_2)$ and
$\B(f_1,h,f_2)$.

\iiiiind Then $d \sim_{f_1} e$, so by theorem~2.23(xi) $\B(f_1,d,e) \OR
\B(f_1,e,d)$.

\iiiiind If $\B(f_1,d,e)$ then $\B_4(f_1,d,e,f_2)$, so $\B(d,e,f_2)$.

\iiiiind So choose $f$ as $f_1$ or $f_2$, such that $\B(d,e,f)$.

\iiiiind In either case $f \in l$ and $g \sim_f h$,

\iiiiind so by theorem~2.23(xi) $\B(f,g,h) \OR \B(f,h,g)$.

\iiiiind Suppose $\B(f,g,h)$.

\iiiiiind Since $l \meets_g ab$, this implies $f,h \out ab$,

\iiiiiind so $f \simapart_{ab,P} h$.

\iiiiiind Since $h \sim_b c$ theorem~2.23(vii) gives $h \sim_{ab,P} c$.

\iiiiiind Thus $f \simapart_{ab,P} h \sim_{ab,P} c$,

\iiiiiind so $f \in \ext_P T$.

\iiiiiind Thus $\exists f\ (\B(d,e,f) \and f \in \ext_P T)$, i.e., $\CONC$.

\iiiiind This shows that $\B(f,g,h) \imp \CONC$.

\iiiiind Suppose $\B(f,h,g)$.

\iiiiiind Since $l \meets_h bc$, this implies $f,g \out bc$,

\iiiiiind so $f \simapart_{bc,P} g$.

\iiiiiind Since $g \sim_b a$ theorem~2.23(vii) gives $g \sim_{bc,P} a$.

\iiiiiind Thus $f \simapart_{bc,P} g \sim_{bc,P} a$,

\iiiiiind so $f \in \ext_P T$.

\iiiiiind Thus $\exists f\ (\B(d,e,f) \and f \in \ext_P T)$, i.e., $\CONC$.

\iiiiind This shows that $\B(f,h,g) \imp \CONC$.

\iiiiind Thus in both cases $\CONC$ holds.

\iiiind This shows that $g \sim_b a \and h \sim_b c \imp \CONC$.

\iiiind Thus in all cases $\CONC$ holds.

\iiind This shows that $l \meets ab,bc \imp \CONC$.

\iiind Thus in all cases $\CONC$ holds.

\iind This shows that $l \apart ab,bc \imp \CONC$.

\iind Similarly $l \apart bc,ca \imp \CONC$ and $l \apart ca,ab \imp \CONC$.

\iind So in all three cases $\CONC$ holds.

\ind This shows that $\forall^\# d,e\from P\ \CONC$.

This proves the theorem. \qed }

\subhead{2.8. Halflines}

\defn A \i{halfline}, $\halfline ab$, is a pair of $(a,b)$ of separate points,
with equality and apartness relations, and incidence relations $\in$ and $\out$
between points and halflines, defined by
$$\eqalign{
c &\out \halfline ab \iff c \out \seg ab \and b \out \seg ac \cr
c &\in \halfline ab \iff \NOT\, c \out \halfline ab
}\qquad
\eqalign{
\halfline ab &\apart \halfline cd \iff a \apart c \OR b \out \halfline cd \cr
\halfline ab &= \halfline cd \iff a=c \and b \in \halfline cd.
}$$

\medskip\f
(The idea is that $\halfline ab$ is a halfline starting at $a$, going to $b$,
and continuing to infinity.)

\theorem 2.61. (lwCPH is needed for parts~(i,ii,xiii,xiv,xv).)

\item{(i)} Halflines, with the $=$ and $\apart$ relations, form a sharp set.

\item{(ii)} The relations $\in$ and $\out$ are a conjugate pair.

\item{(iii)} $\forall a,b,c\ (a \apart b,c \imp (c \out \halfline ab \iff b
\out \halfline ac))$

\item{(iv)} $\forall a,b,c,d\ (b \apart a,d \imp (c \out \halfline ab \imp c
\out \halfline db \OR d \apart a))$

\item{(v)} $\forall a,b,c,d\ (a \apart b,d \imp
(c \out \halfline ab \imp c \out \halfline ad \OR d \apart b))$

\item{(vi)} $\forall^\# a,b\ \forall c\ (c \out \halfline ab \imp c \apart
a,b)$

\item{(vii)} $\forall^\# a,b\ \forall^\# c,d\ (\halfline ab \apart \halfline
cd \imp a \apart c \OR b \apart d)$

\item{(viii)} $\forall^\# a,b\ \forall c\ ((c \out ab \imp c \out \halfline ab)
\and (c \out \halfline ab \imp c \out \seg ab))$

\item{(ix)} $\forall^\# a,b\ \forall^\# c,d\ (ab \apart cd \imp \halfline ab
\apart \halfline cd)$

\item{(x)} $\forall a,b,c\ (a \apart b,c \imp (\halfline ab = \halfline ac
\iff b \sim_a c))$

\item{(xi)} $\forall a,b,c\ (\B(a,b,c) \imp \halfline ba \apart \halfline bc)$

\item{(xii)} $\forall P\ \forall a,b,c\ (a \in P \and b \simapart_P c \imp c
\out \halfline ab)$

\item{(xiii)} $\forall P\ \forall a,b,c\ (a \in P \and b \sim_P c \and c \out
\halfline ab \imp c \out ab)$

\item{(xiv)} $\forall a,b,c,d\ (a \apart c,d \imp (b \out \halfline ad \imp b
\out \halfline ac \OR c \out \halfline ad))$

\item{(xv)} $\forall a,b,b^*,c\ (\B(b^*,a,b) \and c \out \halfline ab \and
c \out \halfline a{b^*} \imp c \out ab$)

\indentedlayout{

\proof For (i) and (ii) there are seven conditions to prove:

(i,a) $\forall^\#a,b\ \ \halfline ab = \halfline ab$

(i,b) $\forall^\#a,b\ \forall^\#c,d\ \ (\halfline ab \apart \halfline cd \imp
\halfline cd \apart \halfline ab)$

(i,c) $\forall^\#a,b\ \forall^\#c,d\ \forall^\#e,f\ \ (\halfline ab \apart
\halfline ef \imp \halfline ab \apart \halfline cd \OR \halfline cd \apart
\halfline ef)$

(i,d) $\forall^\#a,b\ \forall ^\#c,d\ \ (\NOT\, \halfline ab \apart \halfline cd
\iff \halfline ab = \halfline cd)$

(ii,a) $\forall c\ \forall^\#a,b\ \ (\NOT\, c \out \halfline ab \iff c \in
\halfline ab)$

(ii,b) $\forall c,d\ \forall^\#a,b\ \ (c \out \halfline ab \imp c \apart d \OR d
\out \halfline ab)$

(ii,c) $\forall e\ \forall^\#a,b\ \forall^\#c,d\ \ (e \out \halfline cd \imp e
\out \halfline ab \OR \halfline ab \apart \halfline cd)$

\medbreak

Here are the proofs.

(i,a)

Consider any points $a,b$ such that $a \apart b$.

\ind By theorem~2.40(viii) $b \in \seg ab$,

\ind so $b \in \halfline ab$,

\ind so $\halfline ab = \halfline ab$.

This shows that $\forall^\#a,b\ \ \halfline ab = \halfline ab$.

\medbreak

(i,b)

Consider any points $a,b,c,d$ such that $a \apart b$ and $c \apart d$ and
$\halfline ab \apart \halfline cd$.

\ind Thus $a \apart c \OR b \out \halfline cd$.

\ind It is immediate that $a \apart c \imp c \apart a \imp
\halfline cd \apart \halfline ab$.

\ind Suppose $b \out \halfline cd$.

\iind Thus $b \out \seg cd$ and $d \out \seg cb$.

\iind Then by theorem~2.39(ii) $b \out \seg ad \OR a \apart c$ and
$d \out \seg ab \OR a \apart c$,

\iind so $(b \out \seg ad \and d \out \seg ab) \OR a \apart c$,

\iind so $d \out \halfline ab \OR c \apart a$,

\iind so $\halfline cd \apart \halfline ab$.

\ind This shows that $b \out \halfline cd \imp \halfline cd \apart \halfline
ab$.

\ind Thus in both cases $\halfline cd \apart \halfline ab$.

This shows that $\forall^\#a,b\ \forall^\#c,d\ (\halfline ab \apart \halfline cd
\imp \halfline cd \apart \halfline ab)$.

\medbreak

(i,c) will be proved below.

\medbreak

(i,d) $\forall^\#a,b\ \forall ^\#c,d\ (\NOT\, \halfline ab \apart \halfline cd
\iff \halfline ab = \halfline cd)$ is immediate from the definitions.

\medbreak

(ii,a) $\forall c\ \forall^\#a,b\ (\NOT\, c \out \halfline ab \iff c \in
\halfline ab)$ is immediate from the definition of $\in$.

\medbreak

(ii,b)

Consider any points $c,d,a,b$ such that $a \apart b$ and $c \out \halfline ab$.

\ind Thus $c \out \seg ab$ and $b \out \seg ac$,

\ind so by theorem~2.39(i,ii) $c \apart d \OR d \out \seg ab$ and $b \out \seg
ad \OR d \apart c$,

\ind so $c \apart d \OR (d \out \seg ab \OR b \out \seg ad)$,

\ind so $c \apart d \OR d \out \halfline ab$.

This shows that $\forall c,d\ \forall^\#a,b\ (c \out \halfline ab \imp c \apart
d \OR d \out \halfline ab)$.

\medbreak

(ii,c) will be proved below.

\medbreak

(iii) $\forall a,b,c\ (a \apart b,c \imp (c \out \halfline ab \iff b \out
\halfline ac))$ is immediate from the definition of $\out$.

\medbreak

(iv)

Consider any points $a,b,c,d$ such that $b \apart a,d$ and $c \out \halfline
ab$.

\ind Thus $c \out \seg ab$ and $b \out \seg ac$,

\ind so by theorem~2.39(ii) $c \out \seg db \OR d \apart a$ and $b \out \seg dc
\OR d \apart a$,

\ind so $(c \out \seg db \and b \out \seg dc) \OR d \apart a$,

\ind so $c \out \halfline db \OR d \apart a$.

This shows that $\forall a,b,c,d\ (b \apart a,d \imp (c \out \halfline ab \imp c
\out \halfline db \OR d \apart a))$.

\medbreak

(v)

Consider any points $a,b,c,d$ such that $a \apart b,d$ and $c \out \halfline
ab$.

\ind Thus $c \out \seg ab$ and $b \out \seg ac$.

\ind so by theorem~2.39(ii,i) $c \out \seg ad \OR d \apart b$ and $b \apart d
\OR d \out \seg ac$.

\ind so $(c \out \seg ad \and d \out \seg ac) \OR d \apart b$,

\ind so $c \out \halfline ad \OR d \apart b$.

This shows that $\forall a,b,c,d\ (a \apart b,d \imp (c \out \halfline ab \imp c
\out \halfline ad \OR d \apart b))$.

\medbreak

(vi)

Consider any points $a,b,c$ such that $a \apart b$ and $c \out \halfline ab$.

\ind Then $c \out \seg ab$,

\ind so by theorem~2.40(iv) $c \apart a,b$.

This shows that $\forall^\# a,b\ \forall c\ (c \out \halfline ab \imp c \apart
a,b)$.

\medbreak

(vii)

Consider any points $a,b,c,d$ such that $a \apart b$ and $c \apart d$ and
$\halfline ab \apart \halfline cd$.

\ind This means that $a \apart c \OR b \out \halfline cd$,

\ind so by part~(vi) $a \apart c \OR b \apart d$.

This shows that $\forall^\# a,b\ \forall^\# c,d\ (\halfline ab \apart \halfline
cd \imp a \apart c \OR b \apart d)$.

\medbreak

(viii)

Consider any points $a,b,c$ such that $a \apart b$.

\ind Suppose $c \out ab$.

\iind Then by theorem~2.40(i) $c \out \seg ab$;

\iind also, $b \out ac$,

\iind so by theorem~2.40(i) $b \out \seg ac$.

\iind Thus $c \out \halfline ab$.

\ind This shows that $c \out ab \imp c \out \halfline ab$.

\ind By definition $c \out \halfline ab \imp c \out \seg ab$.

This shows that $\forall^\# a,b\ \forall c\ ((c \out ab \imp c \out \halfline
ab) \and (c \out \halfline ab \imp c \out \seg ab))$.

\medbreak

(ix)

Consider any points $a,b,c,d$ such that $a \apart b$ and $c \apart d$ and $ab
\apart cd$.

\ind Then by axiom~1.3 $a;b \out cd$.

\ind Suppose $a \out cd$.

\iind Then $a \apart c$,

\iind so $\halfline ab \apart \halfline cd$.

\ind This shows that $a \out cd \imp \halfline ab \apart \halfline cd$.

\ind Suppose $b \out cd$.

\iind Then by part~(viii) $b \out \halfline cd$,

\iind so $\halfline ab \apart \halfline cd$.

\ind This shows that $b \out cd \imp \halfline ab \apart \halfline cd$.

\ind Thus in both cases $\halfline ab \apart \halfline cd$.

This shows that $\forall^\# a,b\ \forall^\# c,d\ (ab \apart cd \imp \halfline ab
\apart \halfline cd)$.

\medbreak

(x)

Consider any points $a,b,c$ such that $a \apart b,c$.

\ind Suppose $\halfline ab = \halfline ac$.

\iind Then $b \in \halfline ac$,

\iind so by part~(viii) $b \in ac$,

\iind so $b \sim_{a,ac} c \OR b \simapart_{a,ac} c$.

\iind Suppose $b \simapart_{a,ac} c$.

\iiind This means $\B(b,a,c)$,

\iiind so by theorem~2.40(ii) $b \out \seg ac$ and $c \out \seg ab$,

\iiind so $b \out \halfline ac$,

\iiind contrary to $b \in \halfline ac$ above.

\iind This rules out $b \simapart_{a,ac} c$.

\iind Hence $b \sim_{a,ac} c$,

\iind so $b \sim_a c$.

\ind This shows that $\halfline ab = \halfline ac \imp b \sim_a c$.

\ind Conversely, suppose $b \sim_a c$ and $\halfline ab \apart \halfline ac$.

\iind Then $b \out \halfline ac$,

\iind so $b \out \seg ac$ and $c \out \seg ab$.

\iind Now by part~(vi) $b \apart c$,

\iind so by theorem~2.23(xi) $\B(a,b,c) \OR \B(a,c,b)$,

\iind so by theorem~2.40(ix) $b \in \seg ac \OR c \in \seg ab$,

\iind which gives a contradiction.

\ind This shows that $b \sim_a c \imp \halfline ab = \halfline ac$.

This shows that $\forall a,b,c\ (a \apart b,c \imp (\halfline ab = \halfline ac
\iff b \sim_a c))$.

\medbreak

(xi)

Consider any points $a,b,c$ such that $\B(a,b,c)$.

\ind By theorem~2.40(ii) $a \out \seg bc$ and $c \out \seg ba$,

\ind so by definition $a \out \halfline bc$,

\ind so $\halfline ba \apart \halfline bc$.

This shows that $\forall a,b,c\ (\B(a,b,c) \imp \halfline ba \apart \halfline
bc)$.

\medbreak

(xii)

Consider any plane $P$ and any points $a,b,c$ such that $a \in P$ and $b
\simapart_P c$.

\ind By theorem~2.44 $c \out \seg ab$ and $b \out \seg ac$.

\ind Thus $c \out \halfline ab$.

This shows that $\forall P\ \forall a,b,c\ (a \in P \and b \simapart_P c \imp c
\out \halfline ab)$.

\medbreak

(xiii)

Consider any plane $P$ and any points $a,b,c$ such that $a \in P$ and $b \sim_P
c$ and $c \out \halfline ab$.

\ind Then $c \out \seg ab$ and $b \out \seg ac$,

\ind so by theorem~2.40(iv) $c \apart b$.

\ind Consider any point $d \in bc$.

\iind By theorem~2.26(i) $\B(d,b,c) \OR \B(b,c,d) \OR d \sim_P b,c$.

\iind Suppose $\B(d,b,c)$.

\iiind Since $b \out \seg ac$ theorem~2.39(ii) gives $b \out \seg dc \OR d
\apart a$,

\iiind but by theorem~2.40(ix) $b \in \seg dc$,

\iiind so in fact $d \apart a$.

\iind This shows that $\B(d,b,c) \imp d \apart a$.

\iind Suppose $\B(b,c,d)$.

\iiind Since $c \out \seg ab$ theorem~2.39(ii) gives $c \out \seg db \OR d
\apart a$,

\iiind but by theorem~2.40(ix) $c \in \seg bd$,

\iiind so in fact $d \apart a$.

\iind This shows that $\B(b,c,d) \imp d \apart a$.

\iind Suppose $d \sim_P b,c$.

\iiind Then $d \out P$,

\iiind and, since $a \in P$, this gives $d \apart a$.

\iind This shows that $d \sim_P b,c \imp d \apart a$.

\iind Thus in all three cases $d \apart a$.

\ind This shows that $\forall d\from bc\ d \apart a$,

\ind so by lwCPH $a \out bc$,

\ind so $c \out ab$.

This shows that $\forall P\ \forall a,b,c\ (a \in P \and b \sim_P c \and c \out
\halfline ab \imp c \out ab)$.

\medbreak

(xiv)

Consider any points $a,b,c,d$ such that $a \apart c,d$ and $b \out \halfline
ad$.

\ind Then $b \out \seg ad$ and $d \out \seg ab$,

\ind so by theorem~2.40(iv) $a \apart b$.

\ind By theorem~2.9(i) choose a plane $P$ such that $a \in P$ and $b,c,d \out
P$.

\ind Then $b \simapart_P d \OR b \sim_P d$. (1)

\ind Suppose $b \simapart_P d$.

\iind Then $b \simapart_P c \OR c \simapart_P d$.

\iind By part~(xii) $b \simapart_P c \imp b \out \halfline ac$ and $c
\simapart_P d \imp c \out \halfline ad$.

\iind Thus $b \out \halfline ac \OR c \out \halfline ad$.

\ind This shows that $b \simapart_P d \imp b \out \halfline ac \OR c \out
\halfline ad$. (2)

\ind Suppose $b \sim_P d$.

\iind Then by part~(xiii) $b \out ad$,

\iind so $ab \apart ad$,

\iind so $ab \apart ac \OR ac \apart ad$,

\iind so by part~(ix) $\halfline ab \apart \halfline ac \OR \halfline ac \apart
\halfline ad$,

\iind so $b \out \halfline ac \OR c \out \halfline ad$.

\ind This shows that $b \sim_P d \imp b \out \halfline ac \OR c \out \halfline
ad$. (3)

\ind By (1), (2) and (3), $b \out \halfline ac \OR c \out \halfline ad$.

This shows that $\forall a,b,c,d\ (a \apart c,d \imp (b \out \halfline ad \imp b
\out \halfline ac \OR c \out \halfline ad)$).

\medbreak

(ii,c)

Consider any points $e,a,b,c,d$ such that $a \apart b$ and $c \apart d$ and $e
\out \halfline cd$.

\ind Since $c \apart d$, we have $c \apart a \OR a \apart d$. (1)

\ind The definition of $\apart$ gives $a \apart c \imp \halfline ab \apart
\halfline cd$. (2)

\ind Suppose $a \apart d$.

\iind Then by part~(iv) $e \out \halfline ad \OR a \apart c$. (3)

\iind Suppose $e \out \halfline ad$.

\iiind By part~(xiv) $e \out \halfline ab \OR b \out \halfline ad$,

\iiind so by part~(iii) $e \out \halfline ab \OR d \out \halfline ab$,

\iiind so $e \out \halfline ab \OR \halfline cd \apart \halfline ab$,

\iiind so by part~(i,b) $e \out \halfline ab \OR \halfline ab \apart \halfline
cd$.

\iind This shows that $e \out \halfline ad \imp e \out \halfline ab \OR
\halfline ab \apart \halfline cd$. (4)

\iind By (2), (3) and (4), $e \out \halfline ab \OR \halfline ab \apart
\halfline cd$.

\ind This shows that $a \apart d \imp e \out \halfline ab \OR \halfline ab
\apart \halfline cd$. (5)

\ind By (1), (2) and (5), $e \out \halfline ab \OR \halfline ab \apart
\halfline cd$.

This shows that $\forall e\ \forall^\#a,b\ \forall^\#c,d\ (e \out \halfline cd
\imp e \out \halfline ab \OR \halfline ab \apart \halfline cd)$.

\medbreak

(i,c)

Consider any points $a,b,c,d,e,f$ such that $a \apart b$ and $c \apart d$ and $e
\apart f$ and $\halfline ab \apart \halfline ef$.

\ind Thus $a \apart e \OR b \out \halfline ef$. (1)

\ind Suppose $a \apart e$.

\iind Then $a \apart c \OR c \apart e$,

\iind so $\halfline ab \apart \halfline cd \OR \halfline cd \apart \halfline
ef$.

\ind This shows that $a \apart e \imp \halfline ab \apart \halfline cd \OR
\halfline cd \apart \halfline ef$. (2)

\ind Suppose $b \out \halfline ef$.

\iind By part~(ii,c), $b \out \halfline cd \OR \halfline cd \apart \halfline
ef$,

\iind so $\halfline ab \apart \halfline cd \OR \halfline cd \apart \halfline
ef$.

\ind This shows that $b \out \halfline ef \imp \halfline ab \apart \halfline cd
\OR \halfline cd \apart \halfline ef$. (3)

\ind By (1), (2) and (3), $\halfline ab \apart \halfline cd \OR \halfline cd
\apart \halfline ef$.

This shows that $\forall^\#a,b\ \forall^\#c,d\ \forall^\#e,f\ (\halfline ab
\apart \halfline ef \imp \halfline ab \apart \halfline cd \OR \halfline cd
\apart \halfline ef)$.

\medbreak

(xv)

Consider any points $a,b,b^*,c$ such that $\B(b^*,a,b)$ and $c \out \halfline
ab$ and $c \out \halfline a{b^*}$.

\ind Then $c \out \seg ab$,

\ind so $a \apart b,b^*,c$.

\ind By theorem~2.9(i) choose a plane $P$ such that $a \in P$ and $b,b^*,c \out
P$.

\ind Then $b \simapart_P b^*$,

\ind so by theorem~2.14(iv) $c \sim_P b;b^*$.

\ind By part~(xiii) $c \sim_P b \imp c \out ab$ and $c \sim_P b^* \imp c \out
ab^* = ab$.

\ind Hence $c \out ab$.

This shows that $\forall a,b,b^*,c\ (\B(b^*,a,b) \and c \out \halfline ab \and c
\out \halfline a{b^*} \imp c \out ab)$. \qed }

\subhead{2.9. Angles}

\defn An \i{angle} $\angle abc$ is a triple $(a,b,c)$ of points such that $b
\apart a,c$, with equality and apartness relations defined by
$$\eqalign{
\angle abc = \angle def &\iff (\halfline ba = \halfline ed \and
\halfline bc = \halfline ef) \cr
\angle abc \apart \angle def &\iff (\halfline ba \apart \halfline ed \OR
\halfline bc \apart \halfline ef)
}$$
An angle $\angle abc$ \i{lies in} a plane $P$ iff $a,b,c \in P$.

\theorem 2.62.

\item{(i)} Angles, with the $=$ and $\apart$ relations, form a sharp set.

\item{(ii)} $\forall \angle abc,\angle{a'}{b'}{c'}\ (\angle abc
\apart \angle{a'}{b'}{c'} \imp a \apart a' \OR b \apart b' \OR c \apart c')$

\item{(iii)} $\forall\angle abc, \angle{a'}{b'}{c'}\ (\angle abc \apart
\angle{a'}{b'}{c'} \iff \angle cba \apart \angle{c'}{b'}{a'})$

\item{(iv)} $\forall b\ \forall a,c,d\apart b\ (c \sim_b d \imp \angle abc
= \angle abd)$

\item{(v)} $\forall a,b,c,d\ (b \apart a \and \B(b,c,d) \imp \angle abc =
\angle abd)$

\item{(vi)} $\forall\angle abc, \angle{a'}{b'}{c'}\ (\angle abc =
\angle{a'}{b'}{c'} \iff b=b' \and a \sim_b a' \and c \sim_b c')$

\indentedlayout{

\proof (i) There are four conditions (a)--(d) to check.

(a) \under{$\forall\angle abc\ \angle abc = \angle abc$.} This is immediate.

(b) \under{$\forall\angle abc, \angle def\ (\angle abc \apart \angle def \imp
\angle def \apart \angle abc)$.} This is immediate.

(c) \under{$\forall\angle abc, \angle def, \angle ghi\ (\angle abc \apart \angle
ghi \imp \angle abc \apart \angle def \OR \angle def \apart \angle ghi)$}

Consider any angles $\angle abc$, $\angle def$ and $\angle ghi$ such that
$\angle abc \apart \angle ghi$.

\ind This means $\halfline ba \apart \halfline hg \OR \halfline bc \apart
\halfline hi$,

\ind so $(\halfline ba \apart \halfline ed \OR \halfline ed \apart \halfline
hg) \OR (\halfline bc \apart \halfline ef \OR \halfline ef \apart \halfline
hi)$,

\ind so $\angle abc \apart \angle def \OR \angle def \apart \angle ghi$.

This shows that $\forall\angle abc, \angle def, \angle ghi\ (\angle abc \apart
\angle ghi \imp \angle abc \apart \angle def \OR \angle def \apart \angle ghi)$.

(d) \under{$\forall\angle abc, \angle def\ (\NOT\, \angle abc \apart \angle def
\iff \angle abc = \angle def)$.} This is immediate.

\medbreak

(ii)

Consider any angles $\angle abc$ and $\angle{a'}{b'}{c'}$ such that $\angle abc
\apart \angle{a'}{b'}{c'}$.

\ind This means $\halfline ba \apart \halfline{b'}{a'} \OR \halfline bc \apart
\halfline{b'}{c'}$,

\ind so $(b \apart b' \OR a \out \halfline{b'}{a'}) \OR (b \apart b' \OR c \out
\halfline{b'}{c'})$,

\ind so by theorem~2.61(viii) $a \out \seg{b'}{a'} \OR b \apart b' \OR c \out
\seg{b'}{c'}$,

\ind so by theorem~2.40(iv) $a \apart a' \OR b \apart b' \OR c \apart c'$.

This shows that $\forall \angle abc,\angle{a'}{b'}{c'}\ (\angle abc \apart
\angle{a'}{b'}{c'} \imp a \apart a' \OR b \apart b' \OR c \apart c')$.

\medbreak

(iii) is immediate.

\medbreak

(iv)

Consider any points $b,a,c,d$ such that $a,c,d \apart b$ and $c \sim_b d$.

\ind By theorem~2.61(x) $\halfline bc = \halfline bd$,

\ind so $\angle abc = \angle abd$.

This shows that $\forall b\ \forall a,c,d\apart b\ (c \sim_b d \imp \angle abc =
\angle abd)$.

\medbreak

(v)

Consider any points $a,b,c,d$ such that $b \apart a$ and $\B(b,c,d)$.

\ind By theorem~2.23(iii) $c \sim_b d$,

\ind so by part~(iv) $\angle abc = \angle abd$.

This shows that $\forall a,b,c,d\ (b \apart a \and \B(b,c,d) \imp \angle abc =
\angle abd)$.

\medbreak

(vi)

Consider any angles $\angle abc$ and $\angle{a'}{b'}{c'}$.

\ind Suppose $\angle abc = \angle{a'}{b'}{c'}$.

\iind Then $\halfline ba = \halfline{b'}{a'}$ and $\halfline bc =
\halfline{b'}{c'}$,

\iind so $b=b'$,

\iind so by theorem~2.61(vii) $\halfline ba = \halfline b{a'}$ and $\halfline
bc = \halfline b{c'}$,

\iind so by theorem~2.61(x) $a \sim_b a'$ and $c \sim_b c'$.

\ind This shows that $\angle abc = \angle{a'}{b'}{c'} \imp b=b' \and
a \sim_b a' \and c \sim_b c'$.

\ind Conversely, suppose $b=b'$ and $a \sim_b a'$ and $c \sim_b c'$.

\iind By parts~(iii,iv,ii) $\angle abc = \angle{a'}bc = \angle{a'}b{c'} =
\angle{a'}{b'}{c'}$.

\ind This shows that $b=b' \and a \sim_b a' \and c \sim_b c' \imp
\angle abc = \angle{a'}{b'}{c'}$.

This shows that $\forall\angle abc, \angle{a'}{b'}{c'}\ (\angle abc =
\angle{a'}{b'}{c'} \iff b=b' \and a \sim_b a' \and c \sim_b c')$. \qed }

\defn For any angle $\angle abc$ and any point $d$,

\blob $d$ is \i{outside} $\angle abc$, $d \out \angle abc$, iff $\exists P\ (b
\in P \and d \simapart_P a,c)$,

\blob $d$ is \i{inside} $\angle abc$, $d \in \angle abc$, iff $\NOT\, d \out
\angle abc$.

\theorem 2.63.

\item{(i)} The relations $\in$ and $\out$ (between points and angles) are a
conjugate pair.

\item{(ii)} $\forall a,b,c,c',d\ (b \apart a,c,c' \and c \sim_b c' \and d \out
\angle abc \imp d \out \angle ab{c'})$

\item{(iii)} $\forall\angle abc\ \forall d,e\ (d \sim_b e \and d \out \angle
abc \imp e \out \angle abc)$

\indentedlayout{

\proof

(i) There are three conditions, (a), (b) and (c), to check.

(a) $\forall \angle abc\ \forall d\ (\NOT\, d \out \angle abc \iff d \in \angle
abc)$. This is true by definition.

\smallbreak

(b)

Consider angle $\angle abc$ and any points $d,d'$ such that $d \out \angle abc$.

\ind Choose a plane $P$ such that $b \in P$ and $d \simapart_P a,c$.

\ind Then by theorem~2.15(i) $d \apart d' \OR d' \simapart_P a,c$,

\ind so $d \apart d' \OR d' \out \angle abc$.

This shows that $\forall\angle abc \ \forall d,d'\ (d \out \angle abc \imp d
\apart d' \OR d' \out \angle abc)$.

\smallbreak

(c)

Consider any angles $\angle abc,\angle{a'}{b'}{c'}$ and any point $d$ such that
$d \out \angle abc$.

\ind Choose a plane $P$ such that $b \in P$ and $d \simapart_P a,c$.

\ind By theorem~1.10(iv) choose a line $l\liesin P$ such that $b' \out l$.

\ind By theorem~1.11(i) choose the plane $P'$ such that $b' \in P'$ and $l
\liesin P'$.

\ind Suppose $P' \apart P$.

\iind Then $P' \meets_l P$.

\iind Since $b' \in P'$ and $b' \out l$, this gives $b' \out P$,

\iind but $b \in P$, so $b \apart b'$.

\ind This shows that $P' \apart P \imp b' \apart b$.~(1)

\ind Also, $a \out P$ and $b \apart a$, so $ba \liesout P$,

\ind so $ba \meets_b P$.

\ind Moreover, $b' \apart a'$, so $b' \apart b \OR b \apart a'$,

\ind so $b' \apart b \OR a' \out ba \OR a' \out P$,

\ind so $b' \apart b \OR a' \out ba \OR a' \simapart_P a \OR a' \sim_P a$.~(2)

\ind By theorem~2.62(ii) $b' \apart b \imp \angle{a'}{b'}{c'} \apart \angle
abc$.~(3)

\ind Suppose $a' \out ba \OR a' \simapart_P a$.

\iind Then by theorem~2.61(viii,xii) $a' \out \halfline ba$,

\iind so, by the definition of $\apart$ for halflines, $\halfline{b'}{a'}
\apart \halfline ba$,

\iind so $\angle{a'}{b'}{c'} \apart \angle abc$.

\ind This shows that $a' \out ba \OR a' \simapart_P a \imp \angle{a'}{b'}{c'}
\apart \angle abc$.~(4)

\ind By (2), (3) and (4), $\angle{a'}{b'}{c'} \apart \angle abc \OR a' \sim_P
a$.~(5)

\ind Similarly, $\angle{a'}{b'}{c'} \apart \angle abc \OR c' \sim_P c$.~(6)

\ind Suppose that $a' \sim_P a$ and $c' \sim_P c$.

\iind Then $d \simapart_P a',c'$,

\iind so by theorem~2.15(iii) $d \simapart_{P'} a',c' \OR P' \apart P$,

\iind so, using (1) and (3), $d \out \angle{a'}{b'}{c'} \OR \angle{a'}{b'}{c'}
\apart \angle abc$.

\ind This shows that $a' \sim_P a \and c' \sim_P c \imp d \out
\angle{a'}{b'}{c'} \OR \angle{a'}{b'}{c'} \apart \angle abc$.~(7)

\ind By (5), (6) and (7), $d \out \angle{a'}{b'}{c'} \OR \angle{a'}{b'}{c'}
\apart \angle abc$.

This shows that $\forall\angle abc,\angle{a'}{b'}{c'}\ \forall d\ (d \out \angle
abc \imp d \out \angle{a'}{b'}{c'} \OR \angle{a'}{b'}{c'} \apart \angle abc)$.

\smallbreak

This verifies the conditions (a), (b) and (c) for $\in$ and $\out$ to be a pair
of conjugate relations.

\medbreak

(ii)

Consider any points $a,b,c,c',d$ such that $b \apart a,c,c'$ and $c \sim_b c'$
and $d \out \angle abc$.

\ind By part~(i), $d \out \angle ab{c'} \OR \angle ab{c'} \apart \angle abc$.

\ind On the other hand, since $c \sim_b c'$, theorem~2.61(x) gives $\halfline
bc = \halfline b{c'}$,

\ind so, by definition of equality for angles, $\angle abc = \angle ab{c'}$.

\ind Thus $d \out \angle ab{c'}$.

This shows that $\forall a,b,c,c',d\ (b \apart a,c,c' \and c \sim_a c' \and d
\out \angle abc \imp d \out \angle ab{c'})$.

\medbreak

(iii)

Consider any angle $\angle abc$ and points $d,e$ such that $d \sim_b e$ and $d
\out \angle abc$.

\ind Then $d \apart b$ and $d,e \in bd$.

\ind Choose a plane $P$ such that $b \in P$ and $d \simapart_P a,c$.

\ind Then $d \out P$,

\ind so $bd \liesout P$,

\ind so $P \meets_b bd$,

\ind so by theorem~2.23(v) $d \sim_P e$,

\ind so $e \simapart_P a,c$,

\ind so $e \out \angle abc$.

This shows that $\forall\angle abc\ \forall d,e\ (d \sim_b e \and d \out \angle
abc \imp e \out \angle abc)$. \qed }

\theorem 2.64. $\forall^\text{cp} a,b,c,d\ d \out \angle abc$

\indentedlayout{

\proof

Consider any contraplanar points $a,b,c,d$.

\ind Then $\apart\!(a,b,c,d)$, and $a,b,c$ are contralinear, so $b \out ac$.

\ind Define the plane $P \equiv abc$.

\ind Then $d \out P$,

\ind so $ad \liesout P$,

\ind so $ad \meets_a P$.

\ind Choose a point $e$ such that $\B(a,e,d)$.

\ind Then $e \in ad$ but $e \apart a$, so $e \out P$.

\ind Choose a point $f$ such that $\B(a,c,f)$.

\ind Then $f \in ac \liesin P$,

\ind and, since $b \out ac$, we have $f \apart b$,

\ind so define a line $l \equiv bf \liesin P$.

\ind Now, $b \out ac = af$, so $a \out bf = l$,

\ind so, by $\B(a,c,f)$ and theorem~2.17(vii), $a \sim_{lP} c$.

\ind Note that $e \out P \contains l$, so $e \out l$,

\ind so by theorem~1.11(i) choose the plane $Q$ such that $e \in Q$ and $l
\liesin Q$.

\ind Since $e \out P$ and $e \in Q$, we have $P \apart Q$,

\ind so $P \meets_l Q$,

\ind so by theorem~2.16(ii) $a \sim_Q c$.

\ind Also, $b \in l \liesin Q$,

\ind and, since $a \in P$ and $a \out l$, we have $a \out Q$,

\ind so $ad \liesout Q$,

\ind so $ad \meets_e Q$,

\ind so, since $d \in ad$ and $d \apart e$, this gives $d \out Q$,

\ind so, since $\B(a,e,d)$, this gives $a \simapart_Q d$,

\ind so we have $d \simapart_Q a,c$,

\ind giving $d \out \angle abc$.

This shows that $\forall^\text{cp} a,b,c,d\ d \out \angle abc$. \qed }

\theorem 2.65. $\forall P\ \forall a,b,c,d\from P\ (b \apart c \and a
\simapart_{bc,P} d \imp d \out \angle abc)$

\indentedlayout{

\proof

Consider any plane $P$ and any points $a,b,c,d\from P$ such that $b \apart c$
and $a \simapart_{bc,P} d$.

\ind Then $a,d \out bc$,

\ind so $a,d \apart b,c$,

\ind and $ab, bd \apart bc$.

\ind Choose a point $a^*$ such that $\B(a^*,b,a)$.

\ind Then $a^* \in ab \liesin P$.

\ind Since $a \out bc$, we have $c \out ab = a^*b$, so $a^* \out bc$,

\ind so $a^* \simapart_{bc,P} a$,

\ind so $a^* \sim_{bc,P} d$,

\ind so by theorem~2.25 choose a line $l$ and points $e,f$ such that $c,e,f
\in l$ and $e \sim_b a^*$ and $f \sim_b d$.

\ind Then $e \in a^*b = ab \liesin P$ and $f \in bd \liesin P$ and $e,f \apart
b$ and $e \apart c$,

\ind so $l = ec \liesin P$.

\ind Since $c \out ab=be$, we have $e \out bc$,

\ind so $b \out ec = l$ and $l \apart bc$.

\ind Now,
$$\eqqalign\quad{
e &\sim_{bc,P} a^*
&\text{by theorem~2.23(vii), since $e \sim_b a^*$ and $e \out bc$} \cr
&\sim_{bc,P} d
&\text{by above}\cr
&\sim_{bc,P} f
&\text{by theorem~2.23(vii), since $d \sim_b f$ and $d \out bc$,}\cr
}$$

\ind so since $l \apart bc$ theorem~2.23(vi) gives $e \sim_c f$,

\ind so choose a point $g$ such that $\B(e,g,c)$ and $\B(f,g,c)$,

\ind giving $g \in ec = l \liesin P$ and $e \sim_g f$.

\ind Since $b \out l=eg=cg$, we have $g \out eb=a^*b=ab$ and $g \out bc$,
and $g \apart b$,

\ind so define a line $m \equiv bg$.

\ind Then $m \liesin P$,

\ind and $b \out l=fg$, so $g \out bf=bd$.

\ind Then $a,a^*,c,d,f \out bg \equiv m$.

\ind So
$$\eqqalign\quad{
a &\simapart_{mP} a^* &\text{since $a,a^* \out m$ and $b \in m$}\cr
&\sim_{mP} e
&\text{by theorem~2.23(vii), since $a^* \sim_b e$ and $a^* \out m$}\cr
&\sim_{mP} f
&\text{by theorem~2.23(vii), since $e \sim_g f$ and $f \out m$}\cr
&\sim_{mP} d
&\text{by theorem~2.23(vii), since $f \sim_b d$ and $f \out m$}.\cr
}$$

\ind Also, since $\B(f,g,c)$ and $f,c \out m$ and $g \in m$, we have $f
\simapart_{mP} c$.

\ind Hence $d \simapart_{mP} a,c$.

\ind By theorem~2.16(i) choose a plane $Q$ such that $P \meets_m Q$.

\ind Then $b \in m \liesin Q$,

\ind and by theorem~2.16(ii) $d \simapart_Q a,c$,

\ind so $d \out \angle abc$.

This shows that $\forall P\ \forall a,b,c,d\from P\ (b \apart c \and a
\simapart_{bc,P} d \imp d \out \angle abc)$. \qed }

\theorem 2.66.

\item{(i)} $\forall\angle abc\ \forall d\ (d \out \angle abc \imp d \out
\halfline ba, \halfline bc)$

\item{(ii)} $\forall\angle abc\ (a \sim_b c \imp \forall d\ (d \out \halfline
ba \iff d \out \angle abc))$

\indentedlayout{

\proof

(i)

Consider any angle $\angle abc$ and any point $d \out \angle abc$.

\ind Choose a plane $P$ such that $b \in P$ and $d \simapart_P a,c$.

\ind Then by theorem~2.44 $d \out \seg ba$ and $a \out \seg bd$,

\ind so $d \out \halfline ba$.

\ind Similarly $d \out \seg bc$ and $c \out \seg bd$,

\ind so $d \out \halfline bc$.

This shows that $\forall\angle abc\ \forall d\ (d \out \angle abc \imp d \out
\halfline ba, \halfline bc)$.

\medbreak

(ii)

Consider any angle $\angle abc$ such that $a \sim_b c$.

\ind Consider any point $d \out \halfline ba$.

\iind Then $a,c \apart b$.

\iind By theorem~2.61(x) $\halfline ba = \halfline bc$,

\iind so $d \out \halfline bc$,

\iind so by theorem~2.61(vi) $d \apart a,b,c$.

\iind By theorem~2.9(i) choose a plane $P$ such that $b \in P$ and $a \out P$.

\iind Then $ba \liesout P$,

\iind so $ba \meets_b P$,

\iind so, since $d \apart b$, this gives $d \out ba \OR d \out P$,

\iind so $d \out ba \OR d \simapart_P a \OR d \sim_P a$.~(1)

\iind Suppose $d \out ba$.

\iiind Since $d \apart a$, choose a point $e$ such that $\B(d,e,a)$.

\iiind Now, $b \out ad = ae = de$, so $e \out ba,bd$ and $e \apart b$.

\iiind So $b,a,d$ and $b,a,e$ and $b,d,e$ are all contralinear.

\iiind Choose the plane $Q \equiv bad$.

\iiind Then $e \in ad \liesin Q$,

\iiind so $Q = bde = bae$.

\iiind By theorem~1.4(iv) choose a point $f \out Q$.

\iiind Since $be \liesin Q$, this gives $f \out be$,

\iiind so $b,e,f$ are contralinear,

\iiind so define the plane $R \equiv bef$.

\iiind Since $f \out bde=bae$, we have $d,a \out bef \equiv R$,

\iiind but $e \in R$, so $d \simapart_R a$.

\iiind Since $a \out R$ we have $ba \liesout R$,

\iiind so $R \meets_b ba$,

\iiind so since $a \sim_b c$ theorem~2.23(v) gives $a \sim_R c$.

\iiind Then since $b \in R$ and $d \simapart_R a \sim_R c$ this gives $d \out
\angle abc$.

\iind This shows that $d \out ba \imp d \out \angle abc$.~(2)

\iind Suppose $d \simapart_P a$.

\iiind Since $ba \meets_b P$ and $a \sim_b c$, theorem~2.23(v) gives $a \sim_P
c$.

\iiind Since $b \in P$ and $d \simapart_P a \sim_P c$ this gives $d \out \angle
abc$.

\iind This shows that $d \simapart_P a \imp d \out \angle abc$.~(3)

\iind Suppose $d \sim_P a$.

\iiind Since $b \in P$ and $d \out \halfline ba$, theorem~2.61(xiii) gives $d
\out ba$.

\iind This shows that $d \sim_P a \imp d \out ba$.~(4)

\iind By (1), (2), (3) and (4), $d \out \angle abc$.

\ind This shows that $\forall d\ (d \out \halfline ba \imp d \out \angle abc)$.

\ind The converse is given by part~(i).

This shows that $\forall\angle abc\ (a \sim_b c \imp \forall d\ (d \out
\halfline ba \iff d \out \angle abc))$. \qed }

\theorem 2.67. $\forall a,b,c,d\ (b \apart a,c \and \B(a,d,c) \imp d \in \angle
abc)$.

\indentedlayout{

\proof

Consider any points $a,b,c,d$ such that $b \apart a,c$ and $\B(a,d,c)$.

\ind Suppose $d \out \angle abc$.

\iind Choose a plane $P$ such that $b \in P$ and $d \simapart_P a,c$.

\iind Since $a \sim_P c$ and $\B(a,d,c)$, theorem~2.14(vi) gives $d \sim_P a,c$,

\iind which is a contradiction.

\ind This shows that $d \in \angle abc$.

This shows that $\forall a,b,c,d\ (b \apart a,c \and \B(a,d,c) \imp d \in \angle
abc)$. \qed }

\theorem 2.68. $\forall^\text{cl} a,b,c\ \forall d\ (d \in \angle abc \and d
\out ba,bc \iff c \sim_{ba,abc} d \and a \sim_{bc,abc} d)$

\indentedlayout{

\proof

Consider any contralinear points $a,b,c$ and any point $d$.

\ind Define the plane $P \equiv abc$.

\ind Suppose $d \in \angle abc$ and $d \out ba,bc$.

\iind By theorem~2.64 $d \in P$,

\iind so $a \sim_{bc,P} d \OR a \simapart_{bc,P} d$.

\iind Theorem~2.65 says $a \simapart_{bc,P} d \imp d \out \angle abc$,

\iind so in fact $a \sim_{bc,P} d$.

\iind Similarly, swapping $a$ and $c$, we show $c \sim_{ba,P} d$.

\ind This shows that $d \in \angle abc \and d \out ba,bc \imp
c \sim_{ba,P} d \and a \sim_{bc,P} d$.

\ind Conversely suppose $c \sim_{ba,P} d$ and $a \sim_{bc,P} d$.

\iind Then $d \in P$ and $d \out ba,bc$,

\iind so $d \apart b$ and $bd \apart ba,bc$,

\iind but also $a \out bc$, so $ba \apart bc$;

\iind thus $\apart\!(ba,bc,bd)$,

\iind so by theorem~2.24(i) $a \simapart_{bd,P} c$,

\iind so choose a point $d' \in bd$ such that $\B(a,d',c)$.

\iind By theorem~2.67 $d' \in \angle abc$.

\iind Since $c \out ba$ theorem~2.17(vii) gives $d' \sim_{ba,P} c \sim_{ba,P}
d$,

\iind and so, since $b,d,d' \in bd$ and $ba \apart bd$, theorem~2.23(vi) gives
$d' \sim_b d$.

\iind Hence by theorem~2.63(iii) $d \in \angle abc$.

\ind This shows that $c \sim_{ba,P} d \and a \sim_{bc,P} d \imp
d \in \angle abc \and d \out ba,bc$.

This shows that $\forall^\text{cl} a,b,c\ \forall d\ (d \in \angle abc \and d
\out ba,bc \iff c \sim_{ba,abc} d \and a \sim_{bc,abc} d)$. \qed }

\subhead{2.10. Halfplanes, cells and polygons}

\defn A \i{halfplane} in a plane $P$ is a pair $(l,a)$, where $l \liesin P$, $a
\in P$ and $a \out l$. $\HP(P)$ is the class of all halfplanes in $P$.
Apartness and equality relations for halfplanes in $P$ are defined by
$$\eqalign{
(l,a) \apart (m,b) &\iff l \apart m \OR a \simapart_{lP} b \cr
(l,a) = (m,b) &\iff l = m \and a \sim_{lP} b.
}$$

\theorem 2.69. For any plane $P$, $(\HP(P),=,\apart)$ is a sharp set.

\indentedlayout{

\proof

Consider any plane $P$.

\ind There are four conditions to prove:

\ind (i) $\forall X:\HP(P)\ X = X$

\ind (ii) $\forall X,Y:\HP(P)\ (X \apart Y \imp Y \apart X)$.

\ind (iii) $\forall X,Y,Z:\HP(P)\ (X \apart Z \imp X \apart Y \OR Y \apart
Z)$

\ind (iv) $\forall X,Y:\HP(P)\ (X = Y \iff \NOT\, X \apart Y)$.

\smallbreak

\ind Here are the proofs.

\smallbreak

\ind (i) is immediate.

\smallbreak

\ind (ii)

\ind Consider any halfplanes $X\equiv(l,a)$, $Y\equiv(m,b)$ in $P$ such that $X
\apart Y$.

\iind Then $l \apart m \OR a \simapart_{lP} b$.

\iind By theorem~2.18(iii) $a \simapart_{lP} b \imp
l \apart m \OR a \simapart_{mP} b$.

\iind So in all cases $l \apart m \OR a \simapart_{mP} b$,

\iind so $Y \apart X$.

\ind This shows that $\forall X,Y:\HP(P)\ (X \apart Y \imp Y \apart X)$.

\smallbreak

\ind (iii)

\ind Consider any halfplanes $X\equiv(l,a)$, $Y\equiv(m,b)$,
$Z\equiv(n,c)$ in $P$ such that $X \apart Z$.

\iind Then $l \apart n \OR a \simapart_{lP} c$.

\iind If $l \apart n$ then $l \apart m \OR m \apart n$.

\iind Suppose $a \simapart_{lP} c$.

\iiind By theorem~2.18(iii) $l \apart m \OR a \simapart_{mP} c$.

\iiind Suppose $a \simapart_{mP} c$.

\iiiind Then $a,b,c \out m$, so by theorem~2.17(v,iii)
$a \simapart_{mP} b \OR b \simapart_{mP} c$,

\iiiind so by theorem~2.18(iii)
$a \simapart_{mP} b \OR m \apart n \OR b \simapart_{nP} c$.

\iiind This shows that $a \simapart_{mP} c \imp
a \simapart_{mP} b \OR m \apart n \OR b \simapart_{nP} c$.

\iiind Thus in any case $l \apart m \OR
a \simapart_{mP} b \OR m \apart n \OR b \simapart_{nP} c$.

\iind This shows that $a \simapart_{lP} c \imp l \apart m \OR a
\simapart_{mP} b \OR m \apart n \OR b \simapart_{nP} c$.

\iind Thus in any case $l \apart m \OR
a \simapart_{mP} b \OR m \apart n \OR b \simapart_{nP} c$,

\iind i.e., $X \apart Y \OR Y \apart Z$.

\ind This shows that $\forall X,Y,Z:\HP(P)\ (X \apart Z \imp X \apart Y
\OR Y \apart Z)$.

\smallbreak

\ind (iv)

\ind Consider any halfplanes $X\equiv(l,a)$, $Y\equiv(m,b)$ in $P$.

\iind Suppose $X = Y$.

\iiind Then $l = m$ and $a \sim_{lP} b$,

\iiind so $\NOT\, l \apart m$ and $\NOT\, a \simapart_{lP} b$,

\iiind so $\NOT(l \apart m \OR a \simapart_{lP} b)$, i.e., $\NOT\, X \apart Y$.

\iind This shows that $X = Y \imp \NOT\, X \apart Y$.

\iind Suppose $\NOT\, X \apart Y$.

\iiind Then $\NOT\, l \apart m$ and $\NOT\, a \simapart_{lP} b$.

\iiind We have $a \out l$ and $b \out m = l$,

\iiind so by theorem~2.17(v) $a \sim_{lP} b \OR a \simapart_{lP} b$,

\iiind so in fact $a \sim_{lP} b$.

\iiind Thus $X = Y$.

\iind This shows that $\NOT\, X \apart Y \imp X = Y$.

\ind This shows that $\forall X,Y:\HP(P)\ (X = Y \iff \NOT\, X \apart Y)$.

This proves the theorem. \qed }

\defn Define the \i{interior} and \i{exterior} relations between a point
$b\from P$ and a halfplane in $P$ by
$$ b \in \int_P\, (l,a) \iff b \sim_{lP} a, \qquad
b \in \ext_P\, (l,a) \iff b \simapart_{lP} a. $$
(In these expressions, \ic{$\in$} does not mean incidence, and $\int_P\,(l,a)$
and $\ext_P\,(l,a)$ have no separate existence: \ic{$\in \int_P$} and \ic{$\in
\ext_P$} should be thought of as single binary relation symbols between points
and halfplanes. The negations of $\in \int_P$ and $\in \ext_P$ are $\notin
\int_P$ and $\notin \ext_P$.)

\theorem 2.70. For any plane $P$,

\item{(i)} $\forall X:\HP(P)\ \forall c\ \NOT(c \in \int_P X \and c
\in \ext_P X)$

\item{(ii)} $\forall X,Y:\HP(P)\ (X \apart Y \iff
\exists c\ ((c \in \int_P X \and c \in \ext_P Y) \OR (c \in \ext_P X
\and c \in \int_P Y)))$

\item{(iii)} $\forall X,Y:\HP(P)\ (X = Y \iff
\forall c\ (c \in \int_P X \iff c \in \int_P Y) \iff
\forall c\ (c \in \ext_P X \iff c \in \ext_P Y))$

\item{(iv)} $\forall X:\HP(P)\ \forall c,d\from P\ (c \in \int_P X \imp c
\apart d \OR d \in \int_P X)$

\item{(v)} $\forall X:\HP(P)\ \forall c,d\from P\ (c \in \ext_P X \imp c
\apart d \OR d \in \ext_P X)$

\item{(vi)} $\forall X,Y:\HP(P)\ \forall c\ (c \in \int_P Y \imp c \in
\int_P X \OR X \apart Y)$

\item{(vii)} $\forall X,Y:\HP(P)\ \forall c\ (c \in \ext_P Y \imp c \in
\ext_P X \OR X \apart Y)$

\item{(viii)} $\forall X:\HP(P)\ \forall a,b,c\ (\B(a,b,c) \and a,c
\in \int_P X \imp b \in \int_P X)$

\item{(ix)} $\forall X:\HP(P)\ \forall a,b,c\ (\B(a,b,c) \and a,c
\in \ext_P X \imp b \in \ext_P X)$

\item{(x)} $\forall X:\HP(P)\ \forall a,b,c\from P\ (\B(a,b,c) \and
a \in \int_P X \imp b \in \int_P X \OR c \in \ext_P X)$

\item{(xi)} $\forall X:\HP(P)\ \forall a,b,c\from P\ (\B(a,b,c) \and
a \in \ext_P X \imp b \in \ext_P X \OR c \in \int_P X)$

\item{(xii)} $\forall X:\HP(P)\ \forall a,b,c\from P\ (\B(a,b,c) \and b \in
\ext_P X \imp a;c \in \ext_P X)$

\item{(xiii)} $\forall^\# a,b\from P\ \exists X:\HP(P)\ (a \in \int_P X \and b
\in \ext_P X)$

\indentedlayout{

\proof

Consider any plane $P$.

\ind (i) is immediate.

\medbreak

\ind (ii)

\ind Consider any halfplanes $X\equiv(l,a)$, $Y\equiv(m,b)$ in $P$.

\iind Suppose $X \apart Y$.

\iiind Then $l \apart m \OR a \simapart_{lP} b$.

\iiind Suppose $l \apart m$.

\iiiind Choose a point $d_1\from l$ such that $d_1 \out m$, and a point
$d_2\from m$ such that $d_2 \out l$.

\iiiind Then $d_1 \apart d_2$, so define the line $n \equiv d_1d_2$.

\iiiind Then $l,m \apart n$, so $l \meets_{d_1} n$ and $m \meets_{d_2} n$.

\iiiind Choose a point $c_1$ such that $\B(d_1,c_1,d_2)$ and a point $c_2$ such
that $\B(c_2,d_1,c_1)$.

\iiiind Then $\B_4(c_2,d_1,c_1,d_2)$, so $\B(c_2,c_1,d_2)$,

\iiiind and $c_1,c_2 \in n \liesin P$ and $c_1,c_2 \out l,m$.

\iiiind So $c_1 \simapart_{lP} c_2$ and by theorem~2.17(vii) $c_1 \sim_{mP}
c_2$.

\iiiind Also $c_1 \sim_{lP} a \OR c_1 \simapart_{lP} a$ and
$c_1 \sim_{mP} b \OR c_1 \simapart_{mP} b$.

\iiiind If $c_1 \sim_{lP} a$ and $c_1 \sim_{mP} b$ then
$c_2 \simapart_{lP} a$ and $c_2 \sim_{mP} b$.

\iiiind If $c_1 \simapart_{lP} a$ and $c_1 \simapart_{mP} b$ then
$c_2 \sim_{lP} a$ and $c_2 \simapart_{mP} b$.

\iiiind Thus in all four cases we have a point $c$ (either $c_1$ or $c_2$)
such that $c \sim_{lP} a \and c \simapart_{mP} b$ or $c \simapart_{lP} a \and c
\sim_{mP} b$,

\iiiind i.e., $\exists c\ ((c \in \int_P X \and c \in \ext_P Y) \OR
(c \in \ext_P X \and c \in \int_P Y))$.

\iiind Thus shows that $l \apart m \imp
\exists c\ ((c \in \int_P X \and c \in \ext_P Y) \OR
(c \in \ext_P X \and c \in \int_P Y))$.

\iiind Suppose $a \simapart_{lP} b$.

\iiiind Thus $b \in \ext_P X$ and $b \in \int_P Y$,

\iiiind so $\exists c\ (c \in \ext_P X \and c \in \int_P Y)$.

\iiind This shows that $a \simapart_{lP} b \imp
\exists c\ (c \in \ext_P X \and c \in \int_P Y)$.

\iiind Thus in both cases $\exists c\ ((c \in \int_P X \and c \in \ext_P Y) \OR
(c \in \ext_P X \and c \in \int_P Y))$.

\iind This shows that $X \apart Y \imp \exists c\ ((c \in \int_P X \and c \in
\ext_P Y) \OR (c \in \ext_P X \and c \in \int_P Y))$.

\iind Conversely suppose $\exists c\ ((c \in \int_P X \and c \in \ext_P Y) \OR
(c \in \ext_P X \and c \in \int_P Y))$.

\iiind Choose such a point $c$.

\iiind Suppose $c \in \int_P X \and c \in \ext_P Y$.

\iiiind Then $c \sim_{lP} a$ and $c \simapart_{mP} b$,

\iiiind so by theorem~2.18(iii) $l \apart m \OR c \simapart_{lP} b$,

\iiiind so $l \apart m \OR a \simapart_{lP} b$,

\iiiind i.e., $X \apart Y$.

\iiind This shows that $c \in \int_P X \and c \in \ext_P Y \imp X \apart Y$.

\iiind Similarly $c \in \ext_P X \and c \in \int_P Y \imp X \apart Y$.

\iiind Thus in both cases $X \apart Y$.

\iind This shows that $\exists c\ ((c \in \int_P X \and c \in \ext_P Y) \OR
(c \in \ext_P X \and c \in \int_P Y)) \imp X \apart Y$.

\ind This proves part~(ii).

\medbreak

\ind (iii)

\ind Consider any halfplanes $X\equiv(l,a)$, $Y\equiv(m,b)$ in $P$.

\iind Suppose $X=Y$.

\iiind Then $l=m$ and $a \sim_{lP} b$.

\iiind Consider any point $c$.

\iiiind Then $c \in \int_P X \iff c \sim_{lP} a \iff c \sim_{lP} b \iff c
\sim_{mP} b \iff c \in \int_P Y$.

\iiind This shows that $\forall c\ (c \in \int_P X \iff c \in \int_P Y)$.

\iind This shows that $X=Y \imp \forall c\ (c \in \int_P X \iff c \in \int_P
Y)$.

\iind Similarly we show that $X=Y \imp
\forall c\ (c \in \ext_P X \iff c \in \ext_P Y)$.

\iind Suppose $\forall c\ (c \in \int_P X \iff c \in \int_P Y)$ and $X
\apart Y$.

\iiind By part~(ii) choose a point $c$ such that $(c \in \int_P X \and
c \in \ext_P Y) \OR ({c \in \ext_P X} \and {c \in \int_P Y})$.

\iiind Suppose $c \in \int_P X \and c \in \ext_P Y$.

\iiiind By hypothesis this implies $c \in \int_P Y$.

\iiiind This contradicts part~(i).

\iiind This rules out $c \in \int_P X \and c \in \ext_P Y$.

\iiind Similarly we rule out $c \in \ext_P X \and c \in \int_P Y$.

\iiind This is a contradiction.

\iind This shows that $\forall c\ (c \in \int_P X \iff c \in \int_P Y)
\imp X = Y$.

\iind Similarly we show that $\forall c\ (c \in \ext_P X \iff c \in
\ext_P Y) \imp X = Y$.

\iind Thus $X = Y \iff
\forall c\ (c \in \int_P X \iff c \in \int_P Y) \iff
\forall c\ (c \in \ext_P X \iff c \in \ext_P Y)$.

\ind This proves part~(iii).

\medbreak

\ind (iv) follows immediately from theorem~2.18(ii).

\smallbreak

\ind (v) follows immediately from theorem~2.18(i).

\medbreak

\ind (vi)

\ind Consider any halfplanes $X\equiv(l,a)$, $Y\equiv(m,b)$ in $P$ and any point
$c \in \int_P Y$.

\iind Thus $c \sim_{mP} b$,

\iind so by theorem~2.18(iv) $c \sim_{lP} b \OR l \apart m$,

\iind so since $a,b,c \out l$ theorem~2.17(v,iii) give
$c \sim_{lP} a \OR a \simapart_{lP} b \OR l \apart m$,

\iind so $c \in \int_P X \OR X \apart Y$.

\ind This shows that $\forall X,Y:\HP(P)\ \forall c\ (c \in \int_P Y \imp c \in
\int_P X \OR X \apart Y)$.

\smallbreak

\ind (vii) is proved similarly to part~(vi).

\smallbreak

\ind (viii,ix) follow immediately from theorem~2.17(vi).

\smallbreak

\ind (x,xi) follow immediately from theorem~2.17(xii).

\medbreak

\ind (xii)

\ind Consider any halfplane $X\equiv(l,d)$ in $P$ and any points $a,b,c\from
P$ such that $\B(a,b,c)$ and $b \in \ext_P X$.

\iind Then $b \simapart_{lP} d$,

\iind so $b \out l$,

\iind so $ac \apart l$,

\iind so $a;c \out l$.

\iind Suppose $a \out l$.

\iiind Since $d \out l$ this implies $a \simapart_{lP} d \OR a \sim_{lP} d$,

\iiind i.e., $a \in \ext_P X \OR a \in \int_P X$,

\iiind but part~(x) gives $a \in \int_P X \imp c \in \ext_P X$,

\iiind so $a;c \in \ext_P X$.

\iind This shows that $a \out l \imp a;c \in \ext_P X$.

\iind Similarly $c \out l \imp a;c \in \ext_P X$.

\iind Thus in either case $a;c \in \ext_P X$.

\ind This shows that $\forall X:\HP(P)\ \forall a,b,c\from P\ (\B(a,b,c) \and
b \in \ext_P X \imp a;c \in \ext_P X)$.

\medbreak

\ind (xiii)

\ind Consider any separate points $a,b \in P$.

\iind Choose a point $c$ such that $\B(a,c,b)$.

\iind Then $c \in ab \liesin P$.

\iind By theorem~1.4(ii) choose a point $d\from P$ such that $d \out ab$.

\iind Then $c \apart d$, so choose the line $l \equiv cd \liesin P$.

\iind Since $d \out ab = ac = bc$ we have $a,b \out cd \equiv l$.

\iind Thus $a \simapart_{lP} b$.

\iind Choose the halfplane $X \equiv (l,a)$.

\iind Then $a \in \int_P X$ and $b \in \ext_P X$.

\iind Thus $\exists X:\HP(P)\ (a \in \int_P X \and b \in \ext_P X)$.

\ind This shows that $\forall^\# a,b\from P\ \exists X:\HP(P)\ (a \in \int_P X
\and b \in \ext_P X)$.

This proves the theorem. \qed }

\defn The \i{complement} of a halfplane $X\equiv(l,a)$ in $P$ is the
halfplane $\compl X\equiv(l,b)$, where $b$ is a point of $P$ chosen such that $a
\simapart_{lP} b$.

\theorem 2.71. For any plane $P$,

\item{(i)} the complement of a halfplane is independent of the choice of
point $b$,

\item{(ii)} $\forall X:\HP(P)\ \forall a\from P\ (a \in \int_P \compl X \iff a
\in \ext_P X)$,

\item{(iii)} $\forall X:\HP(P)\ \forall a\from P\ (a \in \ext_P \compl X \iff a
\in \int_P X)$.

\indentedlayout{

\proof

Consider any plane $P$.

\ind (i)

\ind Consider any halfplane $X\equiv(l,a)$ in $P$.

\iind Consider any points $b,b'$ such that $a \simapart_{lP} b,b'$.

\iiind Then $b \sim_{lP} b'$,

\iiind so $(l,b) = (l,b')$.

\iind This shows that the halfplane $\compl X$ is independent of the choice
of $b$.

\ind This proves part~(i).

\medbreak

\ind (ii,iii)

\ind Consider any halfplane $X\equiv(l,a)$ in $P$.

\iind Then $\compl X \equiv (l,b)$, for some point $b$ such that $a
\simapart_{lP} b$.

\iind So $\forall c\from P\ (c \in \int_P \compl X \iff c \sim_{lP} b \iff c
\simapart_{lP} a \iff c \in \ext_P X)$

\iind and $\forall c\from P\ (c \in \ext_P \compl X \iff c \simapart_{lP} b \iff
c \sim_{lP} a \iff c \in \int_P X)$.

\ind This proves parts~(ii,iii).

This proves the theorem. \qed }

\defn A \i{cell} in a plane $P$ is a sequence $(X_1,\ldots X_m)$ of halfplanes
in $P$, with $m \ge 1$. $\cell(P)$ is the class of all cells in $P$. The
\i{interior}, $\in \int_P$, and \i{exterior}, $\in \ext_P$, relations between a
point $a\from P$ and a cell in $P$ are defined by
$$\eqalign{
a \in \int_P\, (X_1,\ldots X_m)
&\iff a \in \int_P X_1 \and \cdots \and a \in \int_P X_m \cr
a \in \ext_P\, (X_1,\ldots X_m)
&\iff a \in \ext_P X_1 \OR \cdots \OR a \in \ext_P X_m
}$$
with negated relations $\notin \int_P$ and $\notin \ext_P$.

Equality, apartness and order relations for cells in $P$ are defined by
$$\eqalign{
C = D &\iff \forall a\ (a \in \int_P C \iff a \in \int_P D) \cr
C \apart D &\iff
\exists a\ ((a \in \int_P C \and a \in \ext_P D) \OR
(a \in \ext_P C \and a \in \int_P D)) \cr
C \subsetll D &\iff \exists a\ (a \in \ext_P C \and a \in \int_P D) \cr
C \subseteq D &\iff \forall a\ (a \in \int_P C \imp a \in \int_P D) \cr
C \subset D &\iff C \subseteq D \and C \subsetll D
}$$
for any cells $C,D$ in $P$. ($C \subsetll D$ should be pronounced \ic{$D$
protrudes outside $C$}.)

A cell $C \equiv ((l_1,a_1),\ldots (l_m,a_m))$ has a sequence of \i{construction
lines}, $(l_1,\ldots l_m)$; we write $\conlines(C) \equiv (l_1,\ldots l_m)$.
When comparing sequences of construction lines we shall treat them as if they
were sets: $\conlines(D) \subseteq \conlines(D)$ means that every construction
line of $C$ equals a construction line of $D$; $\conlines(C) = \conlines(D)$
means that $C$ and $D$ have equal construction lines (ignoring repetition and
order); and $\conlines(C) \cup \conlines(D)$ means the concatenation of the two
sequences of construction lines.

\theorem 2.72. For any plane $P$,

\item{(i)} $(\cell(P),=,\apart,\subsetll,\subseteq,\subset)$ is a partially
ordered set

\item{(ii)} $\forall (X_1,\ldots X_m),(Y_1,\ldots Y_n):\cell(P)\ ((X_1,\ldots
X_m) \apart (Y_1,\ldots Y_n) \imp m \ne n \OR (m=n \and {\bigvee_{i=1}^m X_i
\apart Y_i}))$

\item{(iii)} $\forall C:\cell(P)\ \forall a\ (a \in \int_P C \OR a \in \ext_P C
\imp a \in P)$

\item{(iv)} $\forall C:\cell(P)\ \forall a,b\from P\ (a \in \int_P C \imp a
\apart b \OR b \in \int_P C)$

\item{(v)} $\forall C:\cell(P)\ \forall a,b\from P\ (a \in \ext_P C \imp a
\apart b \OR b \in \ext_P C)$

\item{(vi)} $\forall C,D:\cell(P)\ \forall a\ (a \in \int_P D \imp a \in
\int_P C \OR C \subsetll D)$

\item{(vii)} $\forall C:\cell(P)\ \forall a\ \NOT(a \in \int_P C
\and a \in \ext_P C)$

\item{(viii)} $\forall C:\cell(P)\
\forall a\from P\ (a \out l_1,\ldots l_m \imp a \in \int_P C \OR a \in \ext_P
C)$, where $\conlines(C) \equiv (l_1,\ldots l_m)$

\item{(ix)} $\forall C:\cell(P)\ \forall a,b,c\ (\B(a,b,c) \and a,c \in \int_P
C \imp b \in \int_P C)$

\item{(x)} $\forall C:\cell(P)\ \forall^\#a,c\from P\ (a \in \int_P C
\imp \exists b\ (\B(a,b,c) \and b \in \int_P C))$

\item{(xi)} $\forall C:\cell(P)\ \forall^\#a,c\from P\ (a \in \ext_P C
\imp \exists b\ (\B(a,b,c) \and b \in \ext_P C \and \forall d\ (\B(a,d,b) \imp d
\in \ext_P C)))$

\item{(xii)} $\forall C:\cell(P)\ \forall a\from\ext_P C\ \exists D:\cell(P)\
(a \in \int_P D \and \forall b\from\int_P D\ b \in \ext_P C)$

\item{(xiii)} $\forall C:\cell(P)\ \forall a,b,c\from P\ (\B(a,b,c) \and
a \in \int_P C \imp b \in \int_P C \OR c \in \ext_P C)$

\item{(xiv)} $\forall C:\cell(P)\ \forall a,b,c\from P\ (\B(a,b,c) \and
b \in \ext_P C \imp a;c \in \ext_P C)$

\item{(xv)} $\forall C:\cell(P)\
\forall a\from\int_P C\ \forall l_1,\ldots l_k \liesin P\ \exists b\from\int_P
C\ b \out l_1,\ldots l_k$

\item{(xvi)} $\forall C,D:\cell(P)\ \forall a\from\int_P C\ \exists b\from\int_P
C\ (b \in \int_P D \OR b \in \ext_P D)$

\indentedlayout{

\proof (I shall prove parts~(vi) and (i) after all the others.)

Consider any plane $P$.

\ind (ii)

\ind Consider any cells $C\equiv(X_1,\ldots X_m)$ and $D\equiv (Y_1,\ldots Y_n)$
in $P$ such that $C \apart D$.

\iind Then $\exists a\ ((a \in \int_P C \and a \in \ext_P D) \OR
(a \in \ext_P C \and a \in \int_P D))$.

\iind Choose such a point $a$.

\iind Suppose $a \in \int_P C \and a \in \ext_P D$.

\iiind Suppose $m = n$.

\iiiind Choose $i:\set{1,\ldots m}$ such that $a \in \ext_P Y_i$.

\iiiind Then, writing $X_i \equiv (l_i,a_i)$ and $Y_i \equiv (l'_i,a'_i)$,
we have $a \simapart_{l'_iP} a'_i$,

\iiiind so by theorem~2.18(iii) $l_i \apart l'_i \OR a \simapart_{l_iP} a'_i$.

\iiiind Suppose $a \simapart_{l_iP} a'_i$.

\iiiiind We have $a \in \int_P X_i$, so $a \sim_{l_iP} a_i$,

\iiiiind so $a_i \simapart_{l_iP} a'_i$.

\iiiind This shows that $a \simapart_{l_iP} a'_i \imp a_i \simapart_{l_iP}
a'_i$.

\iiiind Thus in general $l_i \apart l'_i \OR a_i \simapart_{l_iP} a'_i$,

\iiiind i.e., $X_i \apart Y_i$,

\iiiind so $\bigvee_{i=1}^m X_i \apart Y_i$.

\iiind This shows that $m = n \imp \bigvee_{i=1}^m X_i \apart
Y_i$.

\iiind Hence $m \ne n \OR (m = n \and \bigvee_{i=1}^m X_i \apart
Y_i)$.

\iind This shows that $a \in \int_P C \and a \in \ext_P D \imp {m \ne n} \OR (m
= n \and \bigvee_{i=1}^m X_i \apart Y_i)$.

\iind The same conclusion follows from $a \in \ext_P C \and a \in \int_P D$,

\iind and so the conclusion holds in both cases.

\ind This shows that $\forall (X_1,\ldots X_m),(Y_1,\ldots Y_n):\cell(P)\
((X_1,\ldots X_m) \apart (Y_1,\ldots Y_n) \imp {m \ne n} \OR ({m=n} \and
{\bigvee_{i=1}^m X_i \apart Y_i}))$.

\medbreak

\ind (iii)

\ind Consider any cell $C\equiv(X_1,\ldots X_m)$ in $P$ and any point
$a$.

\iind For each $i:\set{1,\ldots m}$ we have $X_i \equiv (l_i,a_i)$, for some
line $l_i \liesin P$ and point $a_i \from P$.

\iind Suppose $a \in \int_P C$.

\iiind Then $a \in \int_P X_1$,

\iiind i.e., $a \sim_{l_1,P} a_1$,

\iiind so $a \in P$.

\iind This shows that $a \in \int_P C \imp a \in P$.

\iind Suppose $a \in \ext_P C$.

\iiind Choose $i:\set{1,\ldots m}$ such that $a \in \ext_P X_i$.

\iiind Then $a \simapart_{l_i,P} a_i$,

\iiind so $a \in P$.

\iind This shows that $a \in \ext_P C \imp a \in P$.

\iind Hence $a \in \int_P C \OR a \in \ext_P C \imp a \in P$.

\ind This shows that $\forall C:\cell(P)\ \forall a\ (a \in \int_P C \OR a \in
\ext_P C \imp a \in P)$.

\medbreak

\ind (iv)

\ind Consider any cell $C\equiv(X_1,\ldots X_m)$ in $P$ and any points $a,b\from
P$ such that $a \in \int_P C$.

\iind Then $a \in \int_P X_1 \and \cdots \and a \in \int_P X_m$.

\iind So, for each $i:\set{1,\ldots m}$, by theorem~2.70(iv) $a \apart b \OR b
\in \int_P X_i$,

\iind so $a \apart b \OR \bigwedge_{i=1}^m b \in \int_P X_i$,

\iind i.e., $a \apart b \OR b \in \int_P C$.

\ind This shows that $\forall C:\cell(P)\ \forall a,b\from P\ (a \in \int_P C
\imp a \apart b \OR b \in \int_P C)$.

\medbreak

\ind (v)

\ind Consider any cell $C\equiv(X_1,\ldots X_m)$ in $P$ and any points $a,b\from
P$ such that $a \in \ext_P C$.

\iind Then choose $i:\set{1,\ldots m}$ such that $a \in \ext_P X_i$.

\iind By theorem~2.70(v) $a \apart b \OR b \in \ext_P X_i$,

\iind so $a \apart b \OR b \in \ext_P C$.

\ind This shows that $\forall C:\cell(P)\ \forall a,b\from P\ (a \in \ext_P C
\imp a \apart b \OR b \in \ext_P C)$.

\medbreak

\ind (vii)

\ind Consider any cell $C\equiv(X_1,\ldots X_m)$ in $P$ and any point $a$ such
that $a \in \int_P C$ and $a \in \ext_P C$.

\iind Then $a \in \int_P X_1 \and \cdots \and a \in \int_P X_m$
and $a \in \ext_P X_1 \OR \cdots \OR a \in \ext_P X_m$,

\iind which contradicts theorem~2.70(i).

\ind This shows that $\forall C:\cell(P)\ \forall a\ \NOT(a \in \int_P C
\and a \in \ext_P C)$.

\medbreak

\ind (viii)

\ind Consider any cell $C \equiv (X_1,\ldots X_m)$ in $P$, where
$X_1 \equiv (l_1,a_1),\ldots X_m \equiv (l_m,a_m)$, and any point $a\from P$
such that $a \out l_1,\ldots l_l$.

\iind Then, for every $i:\set{1,\ldots m}$, $(a \sim_{l_iP} a_i \OR a
\simapart_{l_iP} a_i)$,

\iind i.e., for every $i:\set{1,\ldots m}$, $(a \in \int_P X_i \OR a \in \ext_P
X_i)$,

\iind so $\bigwedge_{i=1}^m a \in \int_P X_i \OR \bigvee_{i=1}^m a \in \ext_P
X_i$,

\iind i.e., $a \in \int_P C \OR a \in \ext_P C$.

\ind This shows that $\forall C\equiv((l_1,a_1),\ldots(l_m,a_m)):\cell(P)\
\forall a\from P\ (a \out l_1,\ldots l_l \imp a \in \int_P C \OR a \in \ext_P
C)$.

\medbreak

\ind (ix)

\ind Consider any cell $C\equiv (X_1,\ldots X_m)$ in $P$ and any points
$a,b,c$ such that $\B(a,b,c)$ and $a,c \in \int_P C$.

\iind Then $a,c \in \int_P X_1 \and \cdots \and a,c \in \int_P X_m$,

\iind so by theorem~2.70(viii) $b \in \int_P X_1 \and \cdots \and
b \in \int_P X_m$,

\iind so $b \in \int_P C$.

\ind This shows that $\forall C:\cell(P)\ \forall a,b,c\ (\B(a,b,c) \and
a,c \in \int_P C \imp b \in \int_P C)$.

\medbreak

\ind (x)

\ind Consider any cell $C \equiv (X_1,\ldots X_m)$ in $P$, and any points
$a_1,\ldots a_m\from P$, and any separate points $a,c \from P$ such that $a \in
\int_P C$.

\iind We have $X_1 \equiv
(l_1,a_1) \and \cdots \and X_m \equiv (l_m,a_m)$, for some lines $l_1,\ldots l_m
\liesin P$ and points $a_1,\ldots a_m \from P$.

\iind Then $a \in \int_P X_1 \and \cdots \and a \in \int_P X_m$,

\iind so $a \out l_1,\ldots l_m$.

\iind Define an inductive hypothesis $P_k$, for any $k:\set{1,\ldots m}$, as
\newline $\exists b\ (\B(a,b,c) \and b \in \int_P X_1 \and \cdots \and b \in
\int_P X_k)$.

\iind By theorem~2.17(x) choose a point $b$ such that $\B(a,b,c)$ and
$b \sim_{l_1P} a$.

\iind Then $b \sim_{l_1P} a \sim_{l_1P} a_1$, so $b \in \int_P X_1$.

\iind Thus $\exists b\ (\B(a,b,c) \and b \in \int_P X_1)$, which is $P_1$.

\iind Consider any $k:\set{1,\ldots m-1}$ such that $P_k$ holds.

\iiind Choose a point $b$ such that $\B(a,b,c)$ and $b \in \int_P X_1 \and
\cdots \and b \in \int_P X_k$.

\iiind By theorem~2.17(x) choose a point $b'$ such that $\B(a,b',b)$ and $b'
\sim_{l_{k+1},P} a$.

\iiind Then $\B_4(a,b',b,c)$, so $\B(a,b',c)$.

\iiind By theorem~2.70(viii) $b' \in \int_P X_1 \and \cdots \and b' \in \int_P
X_k$.

\iiind Also $b' \sim_{l_{k+1},P} a \sim_{l_{k+1},P} a_{k+1}$, so $b' \in \int_P
X_{k+1}$.

\iiind Thus $\exists b'\ (\B(a,b',c) \and
b' \in \int_P X_1 \and \cdots \and b' \in \int_P X_{k+1})$, which is $P_{k+1}$.

\iind This shows that $\forall k:\set{1,\ldots m-1}\ (P_k \imp P_{k+1})$.

\iind Hence by induction $P_m$ holds.

\iind This means $\exists b\ (\B(a,b,c) \and b \in \int_P C)$.

\ind This shows that $\forall C:\cell(P)\ \forall^\#a,c\from P\ (a \in \int_P C
\imp \exists b\ (\B(a,b,c) \and b \in \int_P C))$.

\medbreak

\ind (xi)

\ind Consider any cell $C\equiv(X_1,\ldots X_m)$ in $P$ and any separate points
$a,c\from P$ such that $a \in \ext_P C$.

\iind Choose $i:\set{1,\ldots m}$ such that $a \in \ext_P X_i$.

\iind Now $X_i \equiv (l_i,a_i)$, for some line $l_i \liesin P$ and point $a_i
\in P$ such that $a_i \out l_l$,

\iind so $a \simapart_{l_iP} a_i$, so $a \out l_i$,

\iind so by theorem~2.17(x) choose a point $b$ such that $\B(a,b,c)$ and $b
\sim_{l_iP} a$.

\iind Then $b \sim_{l_iP} a \simapart_{l_iP} a_i$,

\iind so $b \in \ext_P X_i$,

\iind so $b \in \ext_P C$.

\iind Consider any point $d$ such that $\B(a,d,b)$.

\iiind By theorem~2.17(vi) $d \sim_{l_iP} a \simapart_{l_iP} a_i$,

\iiind so $d \in \ext_P X_i$,

\iiind so $d \in \ext_P C$.

\iind This shows that $\forall d\ (\B(a,d,b) \imp d \in \ext_P C)$.

\iind Thus $\exists b\ (\B(a,b,c) \and b \in \ext_P C \and \forall d\ (\B(a,d,b)
\imp d \in \ext_P C))$.

\ind This shows that $\forall C:\cell(P)\ \forall^\#a,c\from P\ (a \in \ext_P C
\imp \exists b\ (\B(a,b,c) \and {b \in \ext_P C} \and
\forall d\ (\B(a,d,b) \imp {d \in \ext_P C})))$.

\medbreak

\ind (xii)

\ind Consider any cell $C\equiv((l_1,a_1),\ldots(l_m,a_m))$ in $P$ and any
point $a\in\ext_P C$.

\iind Choose $i:\set{1,\ldots m}$ such that $a\in\ext_P\, (l_i,a_i)$.

\iind This means $a \simapart_{l_i,P} a_i$.

\iind Choose a cell $D \equiv ((l_i,a))$ in $P$.

\iind Then $a \sim_{l_i,P} a$, so $a \in \int_P D$.

\iind For any $b\from\int_P D$, $b \sim_{l_i,P} a \simapart_{l_i,P} a_i$, so
$b \in \ext_P\, (l_i,a_i)$, so $b \in \ext_P C$.

\iind Thus $\exists
D:\cell(P)\ (a \in \int_P D \and \forall b\from\int_P D\ b \in \ext_P C)$.

\ind This shows that $\forall C:\cell(P)\ \forall a\from\ext_P C\ \exists
D:\cell(P)\ (a \in \int_P D \and \forall b\from\int_P D\ b \in \ext_P C)$.

\medbreak

\ind (xiii)

\ind Consider any cell $C\equiv(X_1,\ldots X_m)$ in $P$ and any points
$a,b,c\from P$ such that $\B(a,b,c)$ and $a \in \int_P C$.

\iind Then $\bigwedge_{i=1}^m a \in \int_P X_i$,

\iind so by theorem~2.70(x) $\bigwedge_{i=1}^m (b \in \int_P X_i \OR c \in
\ext_P X_i)$,

\iind so $\bigwedge_{i=1}^m b \in \int_P X_i \OR \bigvee_{i=1}^m c \in \ext_P
X_i$,

\iind i.e., $b \in \int_P C \OR c \in \ext_P C$.

\ind This shows that $\forall C:\cell(P)\ \forall a,b,c\from P\ (\B(a,b,c) \and
a \in \int_P C \imp b \in \int_P C \OR c \in \ext_P C)$.

\medbreak

\ind (xiv)

\ind Consider any cell $C\equiv(X_1,\ldots X_m)$ in $P$ and any points
$a,b,c\from P$ such that $\B(a,b,c)$ and $b \in \ext_P C$.

\iind Choose $i:\set{1,\ldots m}$ such that $b \in \ext_P X_i$.

\iind Then by theorem~2.70(xii) $a;c \in \ext_P X_i$,

\iind so $a;c \in \ext_P C$.

\ind This shows that $\forall C:\cell(P)\ \forall a,b,c\from P\ (\B(a,b,c) \and
b \in \ext_P C \imp a;c \in \ext_P C)$.

\medbreak

\ind (xv)

\ind Consider any cell $C$ in $P$, any point $a\from\int_P C$, and any lines
$l_1,\ldots l_k \liesin P$.

\iind By theorem~2.7(v) choose a line $m\from P$ such that $l_1,\ldots l_k
\apart m$ and $a \in m$ and $m \liesin P$.

\iind Choose a point $d \from m$ such that $d \apart a$.

\iind By part~(x) choose a point $c$ such that $\B(a,c,d)$ and $c \in \int_P
C$.

\iind Then by theorem~2.8(iii) choose a point $b$ such that $\B(a,b,c)$ and $b
\out l_1,\ldots l_k$.

\iind By part~(ix) $b \in \int_P C$.

\iind Thus $\exists b\from\int_P C\ b \out l_1,\ldots l_k$.

\ind This shows that $\forall C:\cell(P)\ \forall a\from\int_P C\ \forall
l_1,\ldots l_k \liesin P\ \exists b\from\int_P C\ b \out l_1,\ldots l_k$.

\medbreak

\ind (xvi)

\ind Consider any cells $C,D$ in $P$ and any point $a\from\int_P C$.

\iind $D$ has construction lines $l_1,\ldots l_n \liesin P$.

\iind By part~(xv) choose a point $b \from \int_P C$ such that $b \out
l_1,\ldots l_n$.

\iind Then by part~(viii) $b \in \int_P D \OR b \in \ext_P D$.

\iind Thus $\exists b\from\int_P C\ (b \in \int_P D \OR b \in \ext_P D)$.

\ind This shows that $\forall C,D:\cell(P)\ \forall a\from\int_P C\ \exists
b\from\int_P C\ (b \in \int_P D \OR b \in \ext_P D)$.

\medbreak

\ind (vi)

\ind Consider any cells $C,D$ in $P$ and any point $a \from \int_P D$.

\iind By part~(xvi) choose a point $b \from \int_P D$ such that $b \in
\int_P C \OR b \in \ext_P C$.

\iind If $b \in \ext_P C$ then $C \subsetll D$.

\iind Suppose $b \in \int_P C$.

\iiind By part~(iv) $b \apart a \OR a \in \int_P C$.

\iiind Suppose $b \apart a$.

\iiiind Choose a point $b^*$ such that $\B(b,a,b^*)$,

\iiiind and by part~(x) choose a point $c$ such that $\B(a,c,b^*)$ and
$c \in \int_P D$.

\iiiind Then $\B_4(b,a,c,b^*)$, so $\B(b,a,c)$,

\iiiind so by part~(xiii) $a \in \int_P C \OR c \in \ext_P C$,

\iiiind so $a \in \int_P C \OR C \subsetll D$.

\iiind This shows that $b \apart a \imp a \in \int_P C \OR C \subsetll D$.

\iiind Thus in both cases $a \in \int_P C \OR C \subsetll D$.

\iind This shows that $b \in \int_P C \imp a \in \int_P C \OR C \subsetll D$.

\iind Thus in both cases $a \in \int_P C \OR C \subsetll D$.

\ind This shows that $\forall C,D:\cell(P)\ \forall a\ (a \in \int_P D \imp a
\in \int_P C \OR C \subsetll D)$.

\medbreak

\ind (i)

\ind The condition $\forall C:\cell(P)\ \NOT\,C \subsetll C$ follows from
part~(vii).

\ind The conditions
$\forall C,D:\cell(P)\ (C = D \iff C \subseteq D \and D \subseteq C)$ and
\newline $\forall C,D:\cell(P)\ (C \apart D \iff C \subsetll D \OR D \subsetll
C)$ are immediate.

\ind The condition $\forall C,D:\cell(P)\ (C \subset D \iff C \subseteq D \and
C \subsetll D)$ is given by the definition.

\ind Consider any cells $C,D,E$ in $P$ such that $C \subsetll E$.

\iind Choose a point $a$ such that $a \in \ext_P C$ and $a \in \int_P E$.

\iind By part~(vi) $a \in \int_P D \OR D \subsetll E$.

\iind If $a \in \int_P D$ then $C \subsetll D$.

\iind Thus $C \subsetll D \OR D \subsetll E$.

\ind This shows that $\forall C,D,E:\cell(P)\ (C \subsetll E \imp C \subsetll D
\OR D \subsetll E)$.

\ind Consider any cells $C,D$ in $P$.

\iind Suppose $C \subseteq D$ and $D \subsetll C$.

\iiind Since $D \subsetll C$ choose a point $a$ such that $a \in \ext_P D$
and $a \in \int_P C$.

\iiind Since $C \subseteq D$ this implies $a \in \int_P D$.

\iiind which contradicts part~(vii).

\iind This shows that $C \subseteq D \imp \NOT\, D \subsetll C$.

\iind Suppose $\NOT\, D \subsetll C$.

\iiind By part~(vi) $\forall a\ (a \in \int_P C \imp a \in \int_P D)$,

\iiind So $C \subseteq D$.

\iind This shows that $\NOT\, D \subsetll C \imp C \subseteq D$.

\ind This shows that $\forall C,D:\cell(P)\ (C \subseteq D \iff \NOT\,
D \subsetll C)$.

\ind Thus $(\cell(P),=,\apart,\subsetll,\subseteq,\subset)$ is a partially
ordered set.

\smallbreak

This proves the theorem. \qed }

\defn The \i{intersection} of any cells $C\equiv(X_1,\ldots X_m)$ and
$D\equiv(Y_1,\ldots Y_n)$ in $P$ is the cell
$$ C \cap D \equiv (X_1,\ldots X_m,Y_1,\ldots Y_n) $$
in $P$. Define $C_1 \cap C_2 \cap \cdots \cap C_k \equiv (\cdots(C_1 \cap C_2)
\cap \cdots C_k)$.

Note that $\conlines(C \cap D) = \conlines(C) \cup \conlines(D)$.

\theorem 2.73. For any plane $P$,

\item{(i)} $\forall C_1,\ldots C_k:\cell(P)\ \forall a\from P\ (a \from
\int_P \, (C_1 \cap \cdots \cap C_k) \iff a \in \int_P C_1 \and \cdots \and a
\in \int_P C_k)$

\item{(ii)} $\forall C_1,\ldots C_k:\cell(P)\ \forall a\from P\ (a \from
\ext_P\, (C_1 \cap \cdots \cap C_k) \iff a \in \ext_P C_1 \OR \cdots \OR a \in
\ext_P C_k)$.

\indentedlayout{

\proof These are immediate. \qed }

\theorem 2.74. $\forall P\ \forall C:\cell(P)\ \forall a\from\int_P C\ \exists
D:\cell(P)\ (a \in \int_P D \and D \subset C)$

\indentedlayout{

\proof

Consider any plane $P$, any cell $C$ in $P$, and any point $a \in \int_P C$.

\ind Choose a point $c\from P$ such that $a \apart c$.

\ind By theorem~2.72(x) choose a point $b$ such that $\B(a,b,c)$ and $b \in
\int_P C$.

\ind By theorem~2.70(xiii) choose a halfplane $X$ such that $a \in \int_P X$
and $b \in \ext_P X$.

\ind Define a cell $D \equiv C \cap (X)$.

\ind By theorem~2.73(i) $D \subseteq C$.

\ind Also $a \in \int_P \, (X)$, so by theorem~2.73(i) $a \in \int_P D$.

\ind Also $b \in \ext_P \, (X)$, so by theorem~2.73(ii) $b \in \ext_P D$,

\ind so $D \subsetll C$,

\ind so $D \subset C$.

\ind Thus $\exists D:\cell(P)\ (a \in \int_P D \and D \subset C)$.

This shows that $\forall P\ \forall C:\cell(P)\ \forall a\from\int_P C\ \exists
D:\cell(P)\ (a \in \int_P D \and D \subset C)$. \qed }

\defn A cell $C$ in $P$ is \i{inhabited}, $\inhab(C)$, iff $\exists a\ a
\in \int_P C$. If not then it is \i{uninhabited}, $\uninhab(C)$.

Cells $C,D$ in $P$ are \i{disjoint}, $\disj(C,D)$, iff $\NOT \exists a\ (a \in
\int_P C \and a \in \int_P D)$.

\theorem 2.75. For any plane $P$,

\item{(i)} $\forall C,D:\cell(P)\ (C \subsetll D \imp \inhab(D))$

\item{(ii)} $\forall C,D:\cell(P)\ (\inhab(D) \imp \inhab(C) \OR C \subsetll D)$

\item{(iii)} $\forall C,D:\cell(P)\ (\inhab(C) \imp \forall a\
(a \in \ext_P D \imp a \in \ext_P C \OR D \subsetll C))$

\item{(iv)} $\forall C,D:\cell(P)\ (\inhab(C) \imp (C \subseteq
D \iff \forall a\ (a \in \ext_P D \imp a \in \ext_P C)))$

\item{(v)} $\forall C,D:\cell(P)\ (\inhab(C) \OR \inhab(D) \imp (C = D \iff
\forall a\ (a \in \ext_P C \iff a \in \ext_P D)))$

\item{(vi)} $\forall C,D:\cell(P)\ (\inhab(C) \and \inhab(D) \imp (\disj(C,D)
\iff \forall a\ (a \in \int_P C \imp a \in \ext_P D) \and \forall a\ ({a \in
\int_P D} \imp a \in \ext_P C)))$

\item{(vii)} $\forall X:\HP(P)\ \uninhab(X,\compl X)$

\item{(viii)} $\forall C,D:\cell(P)\ (\uninhab(D) \imp D \subseteq C \and
\disj(D,C))$

\item{(ix)} $\forall C,D:\cell(P)\ (D \subseteq C \and \uninhab(C) \imp
\uninhab(D))$

\medskip\f
(Why must we assume that $C$ is inhabited in parts~(iii,iv)? Consider the case
where $C \equiv (X,\compl X)$, for some halfplane $X$, and $D$ is a cell to
which all points are exterior.)

\indentedlayout{

\proof

Consider any plane $P$.

\ind (i) is immediate.

\medbreak

\ind (ii)

\ind Consider any cells $C,D$ in $P$ such that $D$ is inhabited.

\iind Choose a point $c \in \int_P D$.

\iind By theorem~2.72(vi) $c \in \int_P C \OR C \subsetll D$.

\iind If $c \in \int_P C$ then $\inhab(C)$.

\iind Hence we have $\inhab(C) \OR C \subsetll D$.

\ind This shows that $\forall C,D:\cell(P)\ (\inhab(D) \imp \inhab(C) \OR C
\subsetll D)$.

\medbreak

\ind (iii)

\ind Consider any cells $C,D$ in $P$ such that $C$ is inhabited.

\iind Choose a point $c \in \int_P C$.

\iind Consider any point $a \in \ext_P D$.

\iiind Then $c,a \in P$,

\iiind so by theorem~2.72(v) $a \apart c \OR c \in \ext_P D$.

\iiind If $c \in \ext_P D$ then $D \subsetll C$.

\iiind Suppose $a \apart c$.

\iiiind By theorem~2.72(xi) choose a point $b$ such that $\B(a,b,c)$ and $b
\in \ext_P D$.

\iiiind Then $b \in P$.

\iiiind Since $c \in \int_P C$ theorem~2.72(xiii) gives $b \in \int_P C \OR a
\in \ext_P C$.

\iiiind If $b \in \int_P C$ then $D \subsetll C$.

\iiiind Thus $a \in \ext_P C \OR D \subsetll C$.

\iiind This shows that $a \apart c \imp a \in \ext_P C \OR D \subsetll C$.

\iiind This in both cases $a \in \ext_P C \OR D \subsetll C$.

\iind This shows that $\forall a\ (a \in \ext_P D \imp a \in \ext_P C \OR
D \subsetll C)$.

\ind This shows that $\forall C,D:\cell(P)\ (\inhab(C) \imp
\forall a\ ({a \in \ext_P D} \imp {a \in \ext_P C} \OR D \subsetll C))$.

\medbreak

\ind (iv)

\ind Consider any cells $C,D$ in $P$ such that $C$ is inhabited.

\iind Suppose $C \subseteq D$.

\iiind Then $\NOT\, D \subsetll C$.

\iiind Consider any point $a$.

\iiiind By part~(iii) $a \in \ext_P D \imp a \in \ext_P C$.

\iiind This shows that $\forall a\ (a \in \ext_P D \imp a \in \ext_P C)$.

\iind This shows that $C \subseteq D \imp \forall a\ (a \in \ext_P D \imp a \in
\ext_P C)$.

\iind Suppose $\forall a\ (a \in \ext_P D \imp a \in \ext_P C)$ and $D
\subsetll C$.

\iiind Since $D \subsetll C$ choose a point $a$ such that $a \in \ext_P D$ and
$a \in \int_P C$.

\iiind Then $a \in \ext_P C$,

\iiind contradicting theorem~2.72(vii).

\iind This shows that $\forall a\ (a \in \ext_P D \imp a \in \ext_P C)
\imp C \subseteq D$.
\ind This shows that $\forall C,D:\cell(P)\ (\inhab(C) \imp (C \subseteq D \iff
\forall a\ (a \in \ext_P D \imp a \in \ext_P C)))$.

\medbreak

\ind (v)

\ind Consider any cells $C,D$ in $P$ such that $C$ or $D$ is inhabited.

\iind Suppose $C = D$.

\iiind Then $C \subseteq D$ and $D \subseteq C$, i.e., $\NOT\, D \subsetll C$
and $\NOT\, C \subsetll D$,

\iiind so by part~(ii) both $C$ and $D$ are inhabited,

\iiind so by part~(iv) $\forall a\ (a \in \ext_P C \iff a \in \ext_P D)$.

\iind This shows that $C = D \imp
\forall a\ (a \in \ext_P C \iff a \in \ext_P D)$.

\iind Suppose $\forall a\ (a \in \ext_P C \iff a \in \ext_P D)$ and $C
\apart D$.

\iiind Choose a point $a$ such that $(a \in \int_P C \and a \in \ext_P
D) \OR ({a \in \ext_P C} \and {a \in \int_P D})$.

\iiind Then $(a \in \int_P C \and a \in \ext_P C) \OR (a \in \ext_P D \and a
\in \int_P D)$,

\iiind contrary to theorem~2.72(vii).

\iind This shows that $\forall a\ (a \in \ext_P C \iff a \in \ext_P D)
\imp C = D$.

\ind This shows that $\forall C,D:\cell(P)\ (\inhab(C) \OR \inhab(D) \imp (C = D
\iff \forall a\ (a \in \ext_P C \iff {a \in \ext_P D})))$.

\medbreak

\ind (vi)

\ind Consider any inhabited cells $C,D$ in $P$.

\iind Suppose $C$ and $D$ are disjoint.

\iiind Consider any point $a \in \int_P C$.

\iiiind Since $D$ is inhabited choose a point $c \in \int_P D$.

\iiiind Then $a,c \in P$.

\iiiind By theorem~2.72(iv) $c \apart a \OR a \in \int_P D$,

\iiiind but $a \in \int_P D$ is impossible since $C$ and $D$ are disjoint,

\iiiind so in fact $c \apart a$,

\iiiind so by theorem~2.72(x) choose a point $b$ such that $\B(a,b,c)$ and
$b \in \int_P C$.

\iiiind Since $c \in \int_P D$ theorem~2.72(xiii) gives $b \in \int_P D \OR a
\in \ext_P D$.

\iiiind But since $b \in \int_P C$ and $\disj(C,D)$, we cannot have $b \in
\int_P D$.

\iiiind So in fact $a \in \ext_P D$.

\iiind This shows that $\forall a\ (a \in \int_P C \imp a \in \ext_P D)$.

\iiind Similarly $\forall a\ (a \in \int_P D \imp a \in \ext_P C)$.

\iind This shows that $\disj(C,D) \imp \forall a\ (a \in \int_P C \imp a \in
\ext_P D) \and \forall a\ (a \in \int_P D \imp {a \in \ext_P C})$.

\iind Suppose $\forall a\ (a \in \int_P C \imp a \in \ext_P D)$ and $\forall a\
(a \in \int_P D \imp a \in \ext_P C)$.

\iiind Consider any point $a$ such that $a \in \int_P C$ and $a \in \int_P D$.

\iiiind This implies $a \in \ext_P D$ and $a \in \ext_P C$,

\iiiind which contradicts theorem~2.72(vii).

\iiind This shows that $C$ and $D$ are disjoint.

\iind This shows that $\forall a\ (a \in \int_P C \imp a \in \ext_P D) \and
\forall a\ (a \in \int_P D \imp a \in \ext_P C) \imp \disj(C,D)$.

\ind This shows that $\forall C,D:\cell(P)\ (\inhab(C) \and \inhab(D) \imp
(\disj(C,D) \iff \forall a\ (a \in \int_P C \imp a \in \ext_P D) \and \forall a\
({a \in \int_P D} \imp a \in \ext_P C)))$.

\medbreak

\ind (vii) follows from theorem~2.71(ii) and theorem~2.70(i).

\medbreak

\ind (viii) follows from (i) and the definition of disjointness.

\smallbreak

\ind (ix) is the contrapositive of (ii).

This proves the theorem. \qed }

\defn A \i{triangular cell} $\tricell abc$ in a plane $P$ is a cell
$\tricell abc \equiv ((ab,c), (bc,a), (ca,b))$, for any contralinear points
$a,b,c\from P$.

\theorem 2.76. For any plane $P$,

\item{(i)} $\forall^\text{cl} a,b,c\from P\ \forall^\text{cl} d,e,f\from P\
(\tricell abc \subsetll \tricell def \iff d;e;f \in \ext_P \tricell abc)$

\item{(ii)} $\forall^\text{cl} a,b,c\from P\ \forall^\text{cl} d,e,f\from P\
(\tricell def \subseteq \tricell abc \iff d,e,f \notin \ext_P \tricell abc)$

\item{(iii)} $\forall^\text{cl} a,b,c\from P\ \tricell abc = \tricell bca =
\tricell cab$.

\indentedlayout{

\proof Consider any plane $P$.

\ind (i)

\ind Consider any contralinear points $a,b,c\from P$ and any contralinear
points $d,e,f\from P$.

\iind Suppose $\tricell abc \subsetll \tricell def$.

\iiind Choose a point $g$ such that $g \in \ext_P \tricell abc$ and $g \in
\int_P \tricell def$.

\iiind By theorem~2.59(ix) choose a point $h$ such that $\B(d,g,h)$ and
$\B(e,h,f)$.

\iiind By theorem~2.72(xiv) $d;h \in \ext_P \tricell abc$ and so
$d;e;f \in \ext_P \tricell abc$.

\iind This shows that $\tricell abc \subsetll \tricell def \imp
d;e;f \in \ext_P \tricell abc$.

\iind Conversely suppose $d \in \ext_P \tricell abc$.

\iiind Choose a point $g_1$ such that $\B(e,g_1,f)$.

\iiind Now $g_1 \in ef$ but $d \out ef$, so $g_1 \apart d$.

\iiind By theorem~2.72(xi) choose a point $g_2$ such that $\B(d,g_2,g_1)$ and
$g_2 \in \ext_P \tricell abc$.

\iiind Since $\B(e,g_1,f)$ and $f \out de$, theorem~2.17(vii) gives $g_1
\sim_{de,P} f$,

\iiind so $g_1 \out de$,

\iiind so since $\B(d,g_2,g_1)$ theorem~2.17(vii) gives $g_2 \sim_{de,P} g_1$,

\iiind so $g_2 \sim_{de,P} g_1 \sim_{de,P} f$.

\iiind Similarly $g_2 \sim_{df,P} e$.

\iiind Since $\B(d,g_2,g_1)$ and $g_1 \in ef$ and $d \out ef$, theorem~2.17(vii)
gives $g_2 \sim_{ef,P} d$.

\iiind Thus $g_2 \in \int_P \tricell def$.

\iiind Hence $\tricell abc \subsetll \tricell def$.

\iind This shows that $d \in \ext_P \tricell abc \imp
\tricell abc \subsetll \tricell def$.

\iind Similarly $e \in \ext_P \tricell abc \imp \tricell abc \subsetll \tricell
def$ and $f \in \ext_P \tricell abc \imp \tricell abc \subsetll \tricell def$.

\iind So $d;e;f \in \ext_P \tricell abc \imp \tricell abc \subsetll \tricell
def$.

\ind This shows that $\forall^\text{cl} a,b,c\from P\ \forall^\text{cl}
d,e,f\from P\ (\tricell abc \subsetll \tricell def \iff d;e;f \in \ext_P
\tricell abc)$.

\medbreak

\ind (ii) is the contrapositive of part~(i).

\smallbreak

\ind (iii) is immediate.

This proves the theorem. \qed }

\theorem 2.77. For any plane $P$, and any contralinear points $a,b,c\from P$
and contralinear points $d,e,f\from P$, the following are equivalent.

\item{(a)} $\triangle abc \apart \triangle def, \triangle efd, \triangle fde,
\triangle edf, \triangle fed, \triangle dfe$

\item{(b)} $\tricell abc \apart \tricell def$

\item{(c)} $a;b;c \in \ext_P \tricell def \OR d;e;f \in \ext_P \tricell abc$

\item{(d)} $a \apart d,e,f \OR b \apart d,e,f \OR c \apart d,e,f$

\item{(e)} $a,b,c \apart d \OR a,b,c \apart e \OR a,b,c \apart f$

\indentedlayout{

\proof

Consider any plane $P$ and any contralinear points $a,b,c\from P$ and
contralinear points $d,e,f\from P$.

\ind \under{(b)$\iff$(c)} This follows immediately from theorem~2.76(i).

\medskip

\ind \under{(c)$\imp$(d)$\OR$(e)}

\ind Suppose $a \in \ext_P \tricell def$.

\iind Then $a \simapart_{de,P} f \OR a \simapart_{ef,P} d \OR a
\simapart_{fd,P} e$.

\iind Suppose $a \simapart_{de,P} f$.

\iiind By theorem~2.17(iii) $a \apart f$,

\iiind and $a \out de$, so $a \apart d,e$.

\iind This shows that $a \simapart_{de,P} f \imp a \apart d,e,f$.

\iind Similarly $a \simapart_{ef,P} d \imp a \apart d,e,f$ and $a
\simapart_{fd,P} e \imp a \apart d,e,f$.

\iind Thus in all three cases $a \apart d,e,f$.

\ind This shows that $a \in \ext_P \tricell def \imp a \apart d,e,f$.

\ind Similarly $b \in \ext_P \tricell def \imp b \apart d,e,f$ and
$c \in \ext_P \tricell def \imp c \apart d,e,f$.

\ind Thus $a;b;c \in \ext_P \tricell def \imp$ (d).

\ind Similarly $d;e;f \in \ext_P \tricell abc \imp$ (e).

\ind Thus (c)$\imp$(d)$\OR$(e).

\medskip

\ind \under{(d)$\iff$(e)}

\ind Suppose $a \apart d,e,f$.

\iind Since $\apart\!(d,e,f)$ we have $b \apart d;e$ and $b \apart e;f$ and $b
\apart f;d$,

\iind so $b \apart d,e \OR b \apart e,f \OR b \apart f,d$.

\iind Similarly $c \apart d,e \OR c \apart e,f \OR c \apart f,d$.

\iind So $b,c \apart d \OR b,c \apart e \OR b,c \apart f$,

\iind i.e., $a,b,c \apart d \OR a,b,c \apart e \OR a,b,c \apart f$.

\ind This shows that $a \apart d,e,f \imp
a,b,c \apart d \OR a,b,c \apart e \OR a,b,c \apart f$.

\ind Similarly $b \apart d,e,f$ and $c \apart d,e,f$ also imply $a,b,c \apart d
\OR a,b,c \apart e \OR a,b,c \apart f$.

\ind Thus (d)$\imp$(e).

\ind The converse is similar.

\medskip

\ind \under{(e)$\imp$(c)}

\ind Suppose $a,b,c \apart d$.

\iind Then $d \out ab;ca$ and $d \out bc;ab$ and $d \out ca;bc$,

\iind so $d \out ab,ca \OR d \out bc,ab \OR d \out ca,bc$.

\iind Suppose $d \out ab,ca$.

\iiind Then $d \sim_{ab,P} c \OR d \simapart_{ab,P} c$ and
$d \sim_{ca,P} b \OR d \simapart_{ca,P} b$.

\iiind If $d \simapart_{ab,P} c$ or $d \simapart_{ca,P} b$ then $d \in \ext_P
\tricell abc$, which gives (c).

\iiind Suppose $d \sim_{ab,P} c$ and $d \sim_{ca,P} b$.

\iiiind By theorem~2.59(vii) choose a point $g$ such that $d \sim_a g$ and
$\B(b,g,c)$.

\iiiind Then $g \in P$.

\iiiind Since $d \apart e,f$, we have $d \apart g \OR g \apart e$ and $d
\apart g \OR g \apart f$.

\iiiind Suppose $d \apart g$.

\iiiiind Since $a \out bc$ we have $ad \apart bc$,

\iiiiind and since $g \in ad,bc$ this implies $d \out bc$,

\iiiiind so $d \sim_{bc,P} a \OR d \simapart_{bc,P} a$,

\iiiiind so $d \in \int_P \tricell abc \OR d \in \ext_P \tricell abc$.

\iiiiind Now $d \in \ext_P \tricell abc$ implies (c).

\iiiiind Suppose $d \in \int_P \tricell abc$.

\iiiiiind By theorem~2.59(xi) $\exists h\from de\ \B(a,h,b) \OR
\allowbreak {\exists h\from
de\ \B(b,h,c)} \OR {\exists h\from de\ \B(c,h,a)}$.

\iiiiiind Suppose $\exists h\from de\ \B(a,h,b)$.

\iiiiiiind Choose a point $h\from de$ such that $\B(a,h,b)$.

\iiiiiiind Then $h \in P$ and $d \out ab = ah = bh$, so $a,b \out dh = de$,

\iiiiiiind so $a \simapart_{de,P} b$,

\iiiiiiind so $a;b \simapart_{de,P} f$,

\iiiiiiind so $a;b \in \ext_P \tricell def$.

\iiiiiind This shows that $\exists h\from de\ \B(a,h,b) \imp
a;b \in \ext_P \tricell def$.

\iiiiiind Similarly $\exists h\from de\ \B(b,h,c) \imp b;c \in \ext_P \tricell
def$ and $\exists h\from de\ \B(c,h,a) \imp c;a \in \ext_P \tricell def$.

\iiiiiind Thus in all three cases we have (c).

\iiiiind This shows that $d \in \int_P \tricell abc \imp (c)$.

\iiiiind Thus in both cases we have (c).

\iiiind This shows that $d \apart g \imp (c)$.~(1)

\iiiind Suppose $g \apart e,f$.

\iiiiind Since $d,e,f$ are contralinear we have $de \apart df$,

\iiiiind so $de \apart eg \OR eg \apart bc \OR bc \apart fg \OR fg \apart df$.

\iiiiind By theorem~1.3(ii) $de \apart eg \imp d \apart g$ and $fg \apart df
\imp g \apart d$.

\iiiiind Suppose $eg \apart bc$.

\iiiiiind Since $g \in eg, bc$ and $g \apart e$ this implies $e \out bc = bg =
cg$,

\iiiiiind so $b,c \out eg$,

\iiiiiind so $b \simapart_{eg,P} c$,

\iiiiiind so by theorem~2.18(iii) $eg \apart ed \OR b \simapart_{ed,P} c$,

\iiiiiind so by theorem~1.3(ii) $g \apart d \OR b;c \simapart_{ed,P} f$.

\iiiiiind If $b;c \simapart_{ed,P} f$ then $b;c \in \ext_P \tricell def$.

\iiiiiind Thus we have $g \apart d \OR b;c \in \ext_P \tricell def$.

\iiiiind This shows that $eg \apart bc \imp g \apart d \OR
b;c \in \ext_P \tricell def$.

\iiiiind Similarly $bc \apart fg \imp g \apart d \OR
b;c \in \ext_P \tricell def$.

\iiiiind Thus in all four cases $g \apart d \OR
b;c \in \ext_P \tricell def$,

\iiiiind and so by (1) we have (c) in all cases.

\iiiind This shows that $g \apart e,f \imp (c)$.

\iiiind Thus in all cases (c) holds.

\iiind This shows that $d \sim_{ab,P} c \and d \sim_{ca,P} b \imp (c)$.

\iiind Thus in all cases (c) holds.

\iind This shows that $d \out ab,ca \imp (c)$.

\iind Similarly $d \out bc,ab \imp (c)$ and $d \out ca,bc \imp (c)$.

\iind Thus in all three cases (c) holds.

\ind This shows that $a,b,c \apart d \imp (c)$.

\ind Similarly $a,b,c \apart e \imp (c)$ and $a,b,c \apart f \imp (c)$.

\ind Thus (e)$\imp$(c).

\medskip

\ind \under{(d)$\imp$(a).} This is immediate.

\medskip

\ind \under{(a)$\imp$(d)$\OR$(e)}

\ind Suppose $\triangle abc \apart \triangle def, \triangle efd, \triangle fde,
\triangle edf, \triangle fed, \triangle dfe$.

\iind Then $a \apart d \OR b \apart e \OR c \apart f$ and
$a \apart e \OR b \apart f \OR c \apart d$ and $a \apart f \OR b \apart d \OR c
\apart e$ and $a \apart e \OR b \apart d \OR c \apart f$ and $a \apart f \OR b
\apart e \OR c \apart d$ and $a \apart d \OR b \apart f \OR c \apart e$,

\iind so $a \apart d,e \OR b \apart d,e \OR a,b \apart d \OR a,b \apart e \OR
c \apart f$

\iind and $a \apart e,f \OR b \apart e,f \OR a,b \apart e \OR a,b \apart f \OR
c \apart d$

\iind and $a \apart f,d \OR b \apart f,d \OR a,b \apart f \OR a,b \apart d \OR
c \apart e$.

\iind Suppose $a \apart d,e$.

\iiind From $a \apart f \OR b \apart d \OR c \apart e$ and
$a \apart f \OR b \apart e \OR c \apart d$ we get $a \apart f \OR b \apart d,e
\OR c \apart d,e \OR b,c \apart d \OR b,c \apart e$.

\iiind Now if $a \apart f$ then we have $a \apart d,e,f$.

\iiind Suppose $b \apart d,e$.

\iiiind Since $d \apart e$ we have $c \apart d;e$,

\iiiind so $a,b,c \apart d \OR a,b,c \apart e$.

\iiind This shows that $b \apart d,e \imp a,b,c \apart d \OR a,b,c \apart e$.

\iiind Similarly $c \apart d,e \imp
a,b,c \apart d \OR a,b,c \apart e$.

\iiind If $b,c \apart d$ then $a,b,c \apart d$.

\iiind If $b,c \apart e$ then $a,b,c \apart e$.

\iiind Thus in all five cases we get (d)$\OR$(e).

\iind This shows that $a \apart d,e \imp $ (d)$\OR$(e).

\iind Similarly (d)$\OR$(e) also follows from $b \apart d,e$ or $a,b \apart d$
or $a,b \apart e$ or $a \apart e,f$ or $b \apart e,f$ or $a,b \apart f$ or $a
\apart f,d$ or $b \apart f,d$.

\iind The remaining case, $c \apart f \and c \apart d \and c \apart e$ also
gives (d).

\iind Thus (d)$\OR$(e) holds in all cases.

\ind This shows that (a)$\imp$(d)$\OR$(e).

\smallskip

\ind Thus (a)$\iff$(b)$\iff$(c)$\iff$(d)$\iff$(e).

\smallskip

This proves the theorem. \qed }

\theorem 2.78. For any plane $P$, triangular cells and triangles are related
by

\item{(i)} $\forall^\text{cl} a,b,c\from P\ \forall^\text{cl} d,e,f\from P\
(\tricell abc = \tricell def \iff \newline \triangle abc = \triangle
def;\triangle efd; \triangle fde; \triangle edf; \triangle fed; \triangle dfe)$

\item{(ii)} $\forall^\text{cl} a,b,c\from P\ \forall d\ (d \in \int_P \tricell
abc \iff d \in \int_P \triangle abc)$

\item{(iii)} $\forall^\text{cl} a,b,c\from P\ \forall d\ (d \in \ext_P \tricell
abc \iff d \in \ext_P \triangle abc)$

\indentedlayout{

\proof

Consider any plane $P$.

\ind (i)

\ind Consider any contralinear points $a,b,c\from P$ and contralinear points
$d,e,f\from P$.

\iind Suppose $\tricell abc = \tricell def$.

\iiind By theorem~2.77 $\NOT(a \apart d,e,f)$ and $\NOT(b \apart d,e,f)$ and
$\NOT(c \apart d,e,f)$.

\iiind Since $\apart\!(d,e,f)$ we have $a \apart d;e$ and $a \apart e;f$ and $a
\apart f;d$,

\iiind so $a \apart d,e \OR a \apart e,f \OR a \apart f,d$.

\iiind Suppose $a \apart d,e$.

\iiiind Together with $\NOT(a \apart d,e,f)$ this implies $a = f$.

\iiind This shows that $a \apart d,e \imp a = f$.

\iiind Similarly $a \apart e,f \imp a = d$
and $a \apart f,d \imp a = e$.

\iiind Thus $a = d;e;f$.

\iiind Similarly $b = d;e;f$ and $c = d;e;f$.

\iiind Since $\apart\!(a,b,c)$ and $\apart\!(d,e,f)$ this implies
${(a = d \and b = e \and c = f)} \OR {(a = e \and b = f \and c = d)} \OR {(a = f
\and b = d \and c = e)} \OR {(a = e \and b = d \and c = f)} \OR {(a = f \and b =
e \and c = d)} \OR {(a = d \and b = f \and c = e)}$,

\iiind so $\triangle abc = \triangle def; \triangle efd; \triangle fde;
\triangle edf; \triangle fed; \triangle dfe$.

\iind This shows that $\tricell abc = \tricell def \imp
\triangle abc = \triangle def; \triangle efd; \triangle fde;
\triangle edf; \triangle fed; \allowbreak \triangle dfe$.

\iind Conversely suppose $\triangle abc = \triangle def$.

\iiind Then $a = d$ and $b = e$ and $c = f$,

\iiind so by theorem~2.77 $\tricell abc = \tricell def$.

\iind This shows that $\triangle abc = \triangle def \imp
\tricell abc = \tricell def$.

\iind Similarly $\tricell abc = \tricell def$ follows from
$\triangle abc = \triangle efd$ or $\triangle abc = \triangle fde$ or $\triangle
abc = \triangle edf$ or $\triangle abc = \triangle fed$ or $\triangle abc =
\triangle dfe$.

\iind Thus $\triangle abc = \triangle def; \triangle efd; \triangle fde;
\triangle edf; \triangle fed; \triangle dfe \imp \tricell abc = \tricell def$.

\ind This shows that $\forall^\text{cl} a,b,c\from P\ \forall^\text{cl}
d,e,f\from P\ (\tricell abc = \tricell def \iff \triangle abc = \triangle
def;\triangle efd; \triangle fde; \triangle edf; \triangle fed; \triangle dfe)$.

\medbreak

\ind (ii)

\ind For any contralinear points $a,b,c\from P$, and any point $d$,
$$\eqalign{
d \in \int_P \tricell abc
&\iff d \in \int_P\, (ab,c) \and d \in \int_P\, (bc,a) \and d \in \int_P\,
(ca,b) \cr
&\iff d \sim_{ab,P} c \and d \sim_{bc,P} a \and d \sim_{ca,P} b \cr
&\iff d \in \int_P \triangle abc.
}$$

\medbreak

\ind (iii)

\ind For any contralinear points $a,b,c\from P$, and any point $d$,
$$\eqalign{
d \in \ext_P \tricell abc
&\iff d \in \ext_P\, (ab,c) \OR d \in \ext_P\, (bc,a) \OR d \in \ext_P\, (ca,b)
\cr
&\iff d \simapart_{ab,P} c \OR d \simapart_{bc,P} a \OR d \simapart_{ca,P} b \cr
&\iff d \in \ext_P \triangle abc.
}$$

This proves the theorem. \qed }

\theorem 2.79. For any plane $P$,

\item{(i)} $\forall^\text{cl} a,b,c\from P\ \forall d\ (d \in \int_P \tricell
abc \imp d \out ab, bc, ca)$

\item{(ii)} $\forall^\text{cl} a,b,c\from P\ \forall d\ (d \in \ext_P \tricell
abc \imp d \out \seg ab, \seg bc, \seg ca)$

\item{(iii)} $\forall^\text{cl} a,b,c\from P\ \inhab(\tricell abc)$

\item{(iv)} $\forall^\text{cl} a,b,c\from P\ \forall l \liesin P\
(a \in l \and b \sim_{lP} c \imp \forall d\ ({d \sim_{ab,P} c} \and {d
\sim_{ca,P} b} \imp d \sim_{lP} b,c))$

\item{(v)} $\forall^\text{cl} a,b,c\from P\ \forall l \liesin P\ (a \sim_{lP}
b,c \imp \forall d\from P\ (d \sim_{lP} a,b,c \OR d \in \ext_P \tricell abc))$

\item{(vi)} $\forall^\text{cl} a,b,c\from P\ \forall l \liesin P\ (a \sim_{lP}
b,c \imp \forall d\from\int_P \tricell abc\ d \sim_{lP} a,b,c)$

\item{(vii)} $\forall^\text{cl} a,b,c\from P\ \forall l\liesin P\ (a \sim_{lP}
b,c \imp \forall d\from l\ d \in \ext_P \tricell abc)$

\item{(viii)} $\forall^\text{cl} a,b,c\from P\ \forall(l,d):\HP(P)\
((a \in l \OR a \sim_{lP} d) \and (b \in l \OR b \sim_{lP} d) \and (c \in l \OR
{c \sim_{lP} d}) \imp \tricell abc \subseteq ((l,d)))$

\item{(ix)} $\forall C:\cell(P)\ \forall^\text{cl} a,b,c\from\int_P
C\ \forall d\from P\ (d \in \int_P C \OR d \in \ext_P \tricell abc)$

\item{(x)} $\forall C:\cell(P)\ \forall^\text{cl} a,b,c\from \int_P C \
{\tricell abc \subseteq C}$

\item{(xi)} $\forall C:\cell(P)\ \forall d\from\int_P C\ \exists^\text{cl}
a,b,c\from P\ (d \in \int_P \tricell abc \and \tricell abc \subseteq C)$

\item{(xii)} $\forall^\text{cl}a,b,c\from P\ \forall^\#d,e\from P\ (a,b,c \out
de \imp \exists f\ (\B(d,e,f) \and \forall g\ (\B(d,f,g) \imp {g \in \ext_P
\tricell abc})))$

\item{(xiii)} Assuming lsCPH, $\forall^\text{cl}a,b,c\from P\ \forall^\#d,e\from
P\ \exists f\ (\B(d,e,f) \and \forall g\ (\B(d,f,g) \imp {g \in \ext_P \tricell
abc}))$

\medskip\f
(Recall that lsCPH is the linear form of the strong closest-point hypothesis,
\S1.7.)

\indentedlayout{

\proof

Consider any plane $P$.

\ind (i)

\ind Consider any contralinear points $a,b,c\from P$ and any point $d\from P$
such that $d \in \int_P \tricell abc$.

\iind Then $d \in \int_P\, (ab,c)$ and $d \in \int_P\, (bc,a)$ and $d \in \int_P
(ca,b)$,

\iind so $d \sim_{ab,P} c$ and $d \sim_{bc,P} a$ and $d \sim_{ca,P} b$,

\iind so $d \out ab,bc,ca$.

\ind This shows that $\forall^\text{cl} a,b,c\from P\ \forall d\ (d \in \int_P
\tricell abc \imp d \out ab, bc, ca)$.

\medbreak

\ind (ii)

\ind Consider any contralinear points $a,b,c\from P$ and any point $d\from P$
such that $d \in \ext_P \tricell abc$.

\iind Then $d \in \ext_P\, (ab,c) \OR d \in \ext_P\, (bc,a) \OR d \in \ext_P
(ca,b)$.

\iind Suppose $d \in \ext_P\, (ab,c)$.

\iiind Then $d \simapart_{ab,P} c$.

\iiind so $d \out ab$,

\iiind so by theorem~2.40(i) $d \out \seg ab$.

\iiind By theorem~2.16(i) choose a plane $Q$ such that $P \meets_{ab} Q$.

\iiind Then $a,b \in Q$ and by theorem~2.16(ii) $d \simapart_Q c$,

\iiind so by theorem~2.44 $d \out \seg ca,\seg bc$.

\iind This shows that $d \in \ext_P\, (ab,c) \imp d \out \seg ab, \seg bc, \seg
ca$.

\iind Similarly $d \in \ext_P\, (bc,a) \imp d \out \seg ab, \seg bc, \seg ca$
and $d \in \ext_P\, (ca,b) \imp d \out \seg ab, \seg bc, \seg ca$.

\iind Thus in all three cases $d \out \seg ab, \seg bc, \seg ca$.

\ind This shows that $\forall^\text{cl} a,b,c\from P\ \forall d\ (d \in \ext_P
\tricell abc \imp d \out \seg ab, \seg bc, \seg ca)$.

\medbreak

\ind (iii)

\ind Consider any contralinear points $a,b,c\from P$.

\iind Choose a point $d$ such that $\B(b,d,c)$.

\iind Then $d \in bc$, but $a \out bc$, so $a \apart d$.

\iind Since $c \out ab$ theorem~2.17(vii) gives $d \sim_{ab,P} c$,

\iind so $d \out ab$.

\iind Similarly $d \sim_{ac,P} b$, so $d \out ac$.

\iind Choose a point $e$ such that $\B(a,e,d)$.

\iind Since $d \out ab$ theorem~2.17(vii) gives $e \sim_{ab,P}
d$.

\iind Thus $e \sim_{ab,P} d \sim_{ab,P} c$.

\iind Similarly $e \sim_{ac,P} b$.

\iind Since $\B(a,e,d)$ and $d \in bc$ and $a \out bc$, theorem~2.17(vii)
gives $e \sim_{bc,P} a$.

\iind Thus $e \in \int_P \tricell abc$,

\iind so $\tricell abc$ is inhabited.

\ind This shows that $\forall^\text{cl} a,b,c\from P\ \inhab(\tricell abc)$.

\medbreak

\ind (iv)

\ind Consider any contralinear points $a,b,c\from P$ and any line
$l \liesin P$ such that $a \in l$ and $b \sim_{lP} c$.

\iind Consider any point $d$ such that $d \sim_{ab,P} c$ and $d \sim_{ca,P}
b$.

\iiind By theorem~2.59(vii) choose a point $e$ such that $d \sim_a e$ and
$\B(b,e,c)$.

\iiind Then $d \in P$ and $e \in ad \liesin P$,

\iiind and by theorem~2.17(vi) $e \sim_{lP} b,c$,

\iiind so $e \out l$, so by theorem~2.23(vii) $d \sim_{lP} e$.

\iiind Thus $d \sim_{lP} e \sim_{lP} b,c$.

\iind This shows that $\forall d\ (d \sim_{ab,P} c \and d \sim_{ca,P} b \imp d
\sim_{lP} b,c)$.

\ind This shows that $\forall^\text{cl} a,b,c\from P\ \forall l \liesin P\
(a \in l \and b \sim_{lP} c \imp \forall d\ ({d \sim_{ab,P} c} \and {d
\sim_{ca,P} b} \imp d \sim_{lP} b,c))$.

\medbreak

\ind (v)

\ind Consider any contralinear points $a,b,c\from P$ and any line $l \liesin P$
such that $a \sim_{lP} b,c$, and any point $d\from P$.

\iind We have $\apart\!(ab,bc,ca)$,

\iind so $d \out ab,bc \OR d \out bc,ca \OR d \out ca,ab$.

\iind Suppose $d \out ab,bc$.

\iiind Then $d \sim_{ab,P} c \OR d \simapart_{ab,P} c$ and
$d \sim_{bc,P} a \OR d \simapart_{bc,P} a$.

\iiind If $d \simapart_{ab,P} c$ or $d \simapart_{bc,P} a$ then $d \in \ext_P
\tricell abc$.

\iiind Suppose $d \sim_{ab,P} c$ and $d \sim_{bc,P} a$.

\iiiind By theorem~2.59(vii) choose a point $e$ such that $d \sim_b e$ and
$\B(a,e,c)$.

\iiiind Then by theorem~2.17(vi) $e \sim_{lP} a,c \sim_{lP} b$,

\iiiind so by theorem~2.26(ii) $\B(d,b,e) \OR \B(b,e,d) \OR d \sim_{lP} b,e$.

\iiiind The first disjunct, $\B(d,b,e)$, is excluded by $d \sim_b e$.

\iiiind If $\B(b,e,d)$ then since $b \out ac$ theorem~2.17(viii) gives $b
\simapart_{ac,P} d$, so $d \in \ext_P \tricell abc$.

\iiiind If $d \sim_{lP} b,e$ then $d \sim_{lP} a,b,c$.

\iiiind Hence $d \sim_{lP} a,b,c \OR d \in \ext_P \tricell abc$.

\iiind This shows that $d \sim_{ab,P} c \and d \sim_{bc,P} a \imp
d \sim_{lP} a,b,c \OR d \in \ext_P \tricell abc$.

\iiind Hence in all cases $d \sim_{lP} a,b,c \OR d \in \ext_P \tricell abc$.

\iind This shows that $d \out ab,bc \imp d \sim_{lP} a,b,c \OR d \in \ext_P
\tricell abc$.

\iind Similarly the same conclusion follows from $d \out bc,ca$ and from $d
\out ca,ab$.

\iind Thus $d \sim_{lP} a,b,c \OR d \in \ext_P \tricell abc$ holds in all
three cases.

\ind This shows that $\forall^\text{cl} a,b,c\from P\ \forall l \liesin P\ (a
\sim_{lP} b,c \imp \forall d\from P\ (d \sim_{lP} a,b,c \OR d \in \ext_P
\tricell abc))$.

\medbreak

\ind (vi,vii) follow immediately from part~(v).

\medbreak

\ind (viii)

\ind Consider any contralinear points $a,b,c\from P$ and any halfplane $(l,d)$
in $P$ such that $a \in l \OR a \sim_{lP} d$ and $b \in l \OR b \sim_{lP} d$ and
$c \in l \OR c \sim_{lP} d$.

\iind The case $a,b,c \in l$ is impossible.

\iind If $a,b \in l$ and $c \sim_{lP} d$ then $ab=l$, so $\forall
e\from\int_P\tricell abc\ e \sim_{lP} c \sim_{lP} d$, i.e., $\tricell abc
\subseteq ((l,d))$.

\iind The same applies if $b,c \in l$ and $a \sim_{lP} d$, or if $a,c \in l$
and $b \sim_{lP} d$.

\iind If $a \in l$ and $b,c \sim_{lP} d$ then by part~(iv) $\forall
e\from\int_P\tricell abc\ e \sim_{lP} d$, so $\tricell abc \subseteq ((l,d))$.

\iind The same applies if $b \in l$ and $a,c \sim_{lP} d$, or if $c \in l$
and $a,b \sim_{lP} d$.

\iind If $a,b,c \sim_{lP} d$ then by part~(vi) $\forall e\from\int_P\tricell
abc\ e \sim_{lP} d$, so $\tricell abc \subseteq ((l,d))$.

\iind Thus in all cases $\tricell abc \subseteq ((l,d))$.

\ind This shows that $\forall^\text{cl} a,b,c\from P\ \forall(l,d):\HP(P)\
((a \in l \OR a \sim_{lP} d) \and (b \in l \OR {b \sim_{lP} d}) \and (c \in l
\OR {c \sim_{lP} d}) \imp \tricell abc \subseteq ((l,d)))$.

\medbreak

\ind (ix)

\ind Consider any cell $C\equiv(X_1,\ldots X_m)$ in $P$, any contralinear
points $a,b,c \from \int_P C$, and any point $d \from P$.

\iind Consider any $i:\set{1,\ldots m}$.

\iiind Then $a,b,c \in \int_P X_i$,

\iiind so $a \sim_{l_i,P} b,c$, where $X_i \equiv (l_i,a_i)$,

\iiind so by part~(v) $d \sim_{l_i,P} a,b,c \OR d \in \ext_P \tricell abc$,

\iiind so $d \in \int_P X_i \OR d \in \ext_P \tricell abc$.

\iind This shows that $\bigwedge_{i=1}^m (d \in \int_P X_i \OR d \in
\ext_P \tricell abc)$.

\iind Hence $\bigwedge_{i=1}^m d \in \int_P X_i \OR d \in \ext_P
\tricell abc$,

\iind so $d \in \int_P C \OR d \in \ext_P \tricell abc$.

\ind This shows that $\forall C:\cell(P)\ \forall^\text{cl} a,b,c\from\int_P
C\ \forall d\from P\ (d \in \int_P C \OR d \in \ext_P \tricell abc)$.

\medbreak

\ind (x) follows immediately from part~(ix).

\medbreak

\ind (xi)

\ind Consider any cell $C$ in $P$ and any point $d\from\int_P C$.

\iind By theorem~1.10(ii) choose a point $a^*\from P$ such that $d \apart a^*$.

\iind By theorem~2.72(x) choose a point $a$ such that $\B(d,a,a^*)$ and $a \in
\int_P C$.

\iind By theorem~1.4(ii) choose a point $b^*\from P$ such that $b^* \out da$.

\iind By theorem~2.72(x) choose a point $b$ such that $\B(d,b,b^*)$ and $b \in
\int_P C$.

\iind Then $a \out db^* = db$, so $a \apart b$ and $d \out ab$.

\iind Choose a point $e$ such that $\B(a,e,b)$.

\iind Then $e \in ab \liesin P$ and $d \out ab$, so $e \apart d$,

\iind so choose a point $c^*$ such that $\B(e,d,c^*)$.

\iind Then $c^* \in de \liesin P$,

\iind so by theorem~2.72(x) choose a point $c$ such that $\B(d,c,c^*)$ and $c
\in \int_P C$.

\iind Then $\B_4(e,d,c,c^*)$, so $\B(e,d,c)$,

\iind and $d \out ab = ae$,

\iind so $a \out de = ec$,

\iind so $c \out ae = ab = eb$, so $a \out bc$ and $b \out ac$ and $e \out
ac,bc$.

\iind Since $\B(e,d,c)$ and $e \in ab$ and $d \out ab$, theorem~2.17(vii)
gives $d \sim_{ab,P} c$.

\iind Theorem~2.17(vii) also gives
$$\eqqalign\quad{
d &\sim_{ac,P} e &\text{since $\B(e,d,c)$ and $e \out ac$} \cr
&\sim_{ac,P} b &\text{since $\B(a,e,b)$ and $b \out ac$,} \cr
}$$

\iind and it also gives
$$\eqqalign\quad{
d &\sim_{bc,P} e &\text{since $\B(e,d,c)$ and $e \out bc$} \cr
&\sim_{bc,P} a &\text{since $\B(a,e,b)$ and $a \out bc$.} \cr
}$$

\iind Thus $d \in \int_P \tricell abc$.

\iind By part~(x) $\tricell abc \subseteq C$.

\iind Hence $\exists^\text{cl} a,b,c\from P\ (d \in \int_P \tricell abc \and
\tricell abc \subseteq C)$.

\ind This shows that $\forall C:\cell(P)\ \forall d\from\int_P C\
\exists^\text{cl} a,b,c\from P\ (d \in \int_P \tricell abc \and \tricell abc
\subseteq C)$.

\medbreak

\ind (xii,xiii)

\ind Consider any contralinear points $a,b,c \from P$ and any separate points
$d,e\from P$.

\iind Abbreviate the desired conclusion
$\exists f\ (\B(d,e,f) \and \forall g\ (\B(d,f,g) \imp g \in \ext_P \tricell
abc))$ to \ic{$\CONC$}.

\iind First we prove $\CONC$ in two special cases, (1) and (2), then we extend
it to more general cases, leading to parts~(xii) and (xiii).

\smallbreak

\iind Suppose $a \sim_{de,P} b,c$.

\iiind Choose a point $f$ such that $\B(d,e,f)$.

\iiind Consider any point $g$ such that $\B(d,f,g)$.

\iiiind Then $f \in de$, so $g \in de$,

\iiiind so by part~(vii) $g \in \ext_P \tricell abc$.

\iiind This shows that $\forall g\ (\B(d,f,g) \imp g \in \ext_P
\tricell abc)$.

\iiind Thus $\exists f\ (\B(d,e,f) \and \forall g\ (\B(d,f,g) \imp g \in \ext_P
\tricell abc))$, i.e., $\CONC$.

\iind This shows that $a \sim_{de,P} b,c \imp \CONC$.~(1)

\smallbreak

\iind Suppose $\exists h_1,h_2\ (ab \meets_{h_1} de \and ac \meets_{h_2} de
\and ((h_1 \sim_a b \and h_2 \sim_a c) \OR b \sim_{de,P} c))$.

\iiind Choose such points $h_1,h_2$.

\iiind By theorem~2.11 choose points $f,f'\from de$ such that $\B(f,d,f')$ and
$\B(f,e,f')$ and $\B(f,h_1,f')$ and $\B(f,h_2,f')$.

\iiind Then $f,f' \in de \liesin P$.

\iiind Since $f,f' \apart h_1,h_2$ we have $f,f' \out ab,ac$,

\iiind so $f \simapart_{ab,P} f'$ and $f \simapart_{ac,P} f'$,

\iiind so $f;f' \simapart_{ab,P} c$.

\iiind Choose $f_1,f_2$ as $f,f'$ or $f',f$, such that $f_1 \simapart_{ab,P} c$.

\iiind Then $f_1,f_2 \in de$ and $\B(f_1,d,f_2)$ and $\B(f_1,e,f_2)$ and
$\B(f_1,h_1,f_2)$ and $\B(f_1,h_2,f_2)$ and $f_1 \simapart_{ac,P} f_2$.

\iiind Suppose $h_1 \sim_a b \and h_2 \sim_a c$.

\iiiind Then $h_1,h_2 \apart a$, so $a \out de$,

\iiiind and since $ab \meets_a ac$ we also have $h_1 \out ac$ and $h_2 \out
ab$, so $h_1 \apart h_2$.

\iiiind Now, using theorem~2.23(vii), $f_1 \simapart_{ab,P} c \sim_{ab,P} h_2$,

\iiiind so by theorem~2.17(xiii) $\B(f_1,h_1,h_2)$,

\iiiind so $\B_4(f_1,h_1,h_2,f_2)$, so $\B(h_1,h_2,f_2)$,

\iiiind so, by theorem~2.17(xiii) and theorem~2.23(vii), $f_2 \simapart_{ac,P}
h_1 \sim_{ac,P} b$.

\iiind This shows that $h_1 \sim_a b \and h_2 \sim_a c \imp f_2 \simapart_{ac,P}
b$.~$(*)$

\iiind Suppose, on the other hand, $b \sim_{de,P} c$.

\iiiind Since $f_1 \apart h_1$ we have $f_1 \out ab$, so $f_1 \apart a$.

\iiiind By theorem~2.18(iv) $de \apart af_1 \OR b \sim_{af_1,P} c$.

\iiiind Suppose $de \apart af_1$.

\iiiiind Then $a \out de$,

\iiiiind so $a \sim_{de,P} b,c \OR a \simapart_{de,P} b,c$.

\iiiiind By (1), $a \sim_{de,P} b,c \imp \CONC$.

\iiiiind Suppose $a \simapart_{de,P} b,c$.

\iiiiiind Then by theorem~2.17(xiii) $\B(a,h_1,b)$ and $\B(a,h_2,c)$,

\iiiiiind so by theorem~2.23(x) $h_1 \sim_a b$ and $h_2 \sim_a c$,

\iiiiiind so, by $(*)$, $f_2 \simapart_{ac,P} b$.

\iiiiind This shows that $a \simapart_{de,P} b,c \imp f_2 \simapart_{ac,P} b$.

\iiiiind Thus, combining the two cases, $\CONC \OR f_2 \simapart_{ac,P} b$.

\iiiind This shows that $de \apart af_1 \imp \CONC \OR f_2 \simapart_{ac,P} b$.

\iiiind Suppose, on the other hand, $b \sim_{af_1,P} c$.

\iiiiind Since $f_1 \simapart_{ab,P} c$ theorem~2.24(ii) gives $f_1 \sim_{ac,P}
b$,

\iiiiind so $f_2 \simapart_{ac,P} f_1 \sim_{ac,P} b$.

\iiiind Thus shows that $b \sim_{af_1,P} c \imp f_2 \simapart_{ac,P} b$.

\iiiind Combining the two cases, $\CONC \OR f_2 \simapart_{ac,P} b$.

\iiind This shows that $b \sim_{de,P} c \imp \CONC \OR f_2 \simapart_{ac,P} b$.

\iiind Combining the two cases, $\CONC \OR f_2 \simapart_{ac,P} b$.

\iiind Suppose $f_2 \simapart_{ac,P} b$.

\iiiind Since $\B(f_1,e,f_2)$ theorem~2.1(v) gives $\B(d,e,f_2) \OR
\B(f_1,e,d)$.

\iiiind Suppose $\B(d,e,f_2)$.

\iiiiind Consider any point $g$ such that $\B(d,f_2,g)$.

\iiiiiind Then $g \in de$,

\iiiiiind and $\B_4(f_1,d,f_2,g)$, so $\B(f_1,f_2,g)$,

\iiiiiind so $\B_4(f_1,h_2,f_2,g)$, so $\B(h_2,f_2,g)$,

\iiiiiind so since $f_2 \out ac$ theorem~2.17(vii) gives $g \sim_{ac,P} f_2
\simapart_{ac,P} b$,

\iiiiiind so $g \in \ext_P \tricell abc$.

\iiiiind This shows that $\forall g\ (\B(d,f_2,g) \imp g \in \ext_P \tricell
abc)$.

\iiiiind Hence $\exists f\ (\B(d,e,f) \and \forall g\ (\B(d,f,g) \imp g \in
\ext_P \tricell abc))$, i.e., $\CONC$.

\iiiind This shows that $\B(d,e,f_2) \imp \CONC$.

\iiiind Similarly, swapping $b,h_1,f_1 \leftrightarrow c,h_2,f_2$, we show
$\B(f_1,e,d) \imp \CONC$.

\iiiind Thus $\CONC$ holds in both cases.

\iiind This shows that $f_2 \simapart_{ac,P} b \imp \CONC$.

\iiind Thus $\CONC$ holds in both cases.

\iind This shows that $\exists h_1,h_2\ (ab \meets_{h_1} de \and ac \meets_{h_2}
de \and ((h_1 \sim_a b \and h_2 \sim_a c) \OR b \sim_{de,P} c)) \imp \CONC$.~(2)

\iind (And similarly the same statement holds with $a,b,c$ permuted.)

\medbreak

\iind For part~(xii), suppose $a,b,c \out de$.

\iiind Then $a \sim_{de,P} b,c \OR a \simapart_{de,P} b,c \OR b
\simapart_{de,P} c,a \OR c \simapart_{de,P} a,b$.

\iiind By (1), $a \sim_{de,P} b,c \imp \CONC$.

\iiind Suppose $a \simapart_{de,P} b,c$.

\iiiind Choose points $h_1,h_2 \from de$ such that $\B(a,h_1,b)$ and
$\B(a,h_2,c)$.

\iiiind Since $a \out de$ we have $ab,ac \apart de$,

\iiiind so $ab \meets_{h_1} de$ and $ac \meets_{h_2} de$.

\iiiind Also, by theorem~2.23(x) $h_1 \sim_a b$ and $h_2 \sim_a c$.

\iiiind Hence $\CONC$ follows by (2).

\iiind This shows that $a \simapart_{de,P} b,c \imp \CONC$.

\iiind Similarly $b \simapart_{de,P} c,a \imp \CONC$ and $c \simapart_{de,P}
a,b \imp \CONC$.

\iiind Thus in all four cases $\CONC$ holds.

\iind This shows that $a,b,c \out de \imp \CONC$, as required for part~(xii).

\medbreak

\iind Now, for part~(xiii), assume lsCPH.

\iiind Suppose $ab,ac \meets de$.

\iiiind Choose the points $h_1,h_2$ such that $ab \meets_{h_1} de$ and $ac
\meets_{h_2} de$.

\iiiind By theorem~2.23(ix) $h_1 \sim_a b \OR h_1 \sim_b a$ and
$h_2 \sim_a c \OR h_2 \sim_c a$.

\iiiind If $h_1 \sim_a b$ and $h_2 \sim_a c$ then $\CONC$ follows by (2).

\iiiind Suppose $h_1 \sim_a b$ and $h_2 \sim_c a$.

\iiiiind Then $h_1 \apart a$ and $h_2 \apart c$,

\iiiiind so $a,c \out de$,

\iiiiind so $bc \apart de$,

\iiiiind so, by theorem~2.28(iv) and lsCPH, $b \out de \OR bc \meets de$.

\iiiiind If $b \out de$ then $\CONC$ follows by part~(xii) above.

\iiiiind Suppose $bc \meets de$.

\iiiiiind Choose the point $h_3$ such that $bc \meets_{h_3} de$.

\iiiiiind Since $b,c,h_3 \in bc$ and $b \sim_{c,bc} b$, theorem~2.21(ii) gives
$b \apart h_3 \OR h_3 \sim_{c,bc} b$,

\iiiiiind so $b \out de \OR h_3 \sim_c b$.

\iiiiiind If $b \out de$ then $\CONC$ follows by part~(xii).

\iiiiiind If $h_3 \sim_c b$ then, since we already have $ac \meets_{h_2} de$ and
$h_2 \sim_c a$, $\CONC$ follows by (2).

\iiiiiind Thus $\CONC$ holds in both cases.

\iiiiind This shows that $bc \meets de \imp \CONC$.

\iiiiind Thus $\CONC$ holds in both cases.

\iiiind This shows that $h_1 \sim_a b \and h_2 \sim_c a \imp \CONC$.

\iiiind Similarly $h_1 \sim_b a \and h_2 \sim_a c \imp \CONC$.

\iiiind Suppose $h_1 \sim_b a$ and $h_2 \sim_c a$.

\iiiiind Then $h_1 \apart b$ and $h_2 \apart c$,

\iiiiind so $b,c \out de$,

\iiiiind so $b \sim_{de,P} c \OR b \simapart_{de,P} c$.

\iiiiind If $b \sim_{de,P} c$ then $\CONC$ follows by (2).

\iiiiind Suppose $b \simapart_{de,P} c$.

\iiiiiind Choose a point $h_3 \from de$ such that $\B(b,h_3,c)$.

\iiiiiind Since $b,c \out de$ we have $bc \apart de$,

\iiiiiind so $bc \meets_{h_3} de$.

\iiiiiind Moreover by theorem~2.23(x) $h_3 \sim_c b$.

\iiiiiind Since we already have $ac \meets_{h_2} de$ and $h_2 \sim_c a$, $\CONC$
follows by (2).

\iiiiind This shows that $b \simapart_{de,P} c \imp \CONC$.

\iiiiind Thus $\CONC$ holds in both cases.

\iiiind This shows that $h_1 \sim_b a \and h_2 \sim_c a \imp \CONC$.

\iiiind Thus $\CONC$ holds in all four cases.

\iiind This shows that $ab,ac \meets de \imp \CONC$.~(3)

\iiind (And similarly the same statement holds with $a,b,c$ permuted.)

\medbreak

\iiind Now we prove $\CONC$ in the general case.

\iiind Since $a,b,c$ are contralinear we have $a;b;c \out de$.

\iiind Suppose $a \out de$.

\iiiind Then $ab,ac \apart de$.

\iiiind Since $bc \meets ab,ac$ theorem~2.33(v) gives $bc \apart de \OR de
\meets ab$ and $bc \apart de \OR de \meets ac$.

\iiiind Suppose $bc \apart de$.

\iiiiind Then, by theorem~2.28(iv) and lsCPH, $b \out de \OR ab \meets de$ and
$b \out de \OR bc \meets de$ and $c \out de \OR ac \meets de$ and $c \out de \OR
bc \meets de$.

\iiiiind If $b,c \out de$ then $\CONC$ follows by part~(xii) above.

\iiiiind If $ab,bc \meets de$ then $\CONC$ follows by (3).

\iiiiind If $ac,bc \meets de$ then $\CONC$ follows by (3).

\iiiiind Hence $\CONC$ holds in all cases.

\iiiind This shows that $bc \apart de \imp \CONC$.

\iiiind If $de \meets ab,ac$ then $\CONC$ follows by (3).

\iiiind Thus $\CONC$ holds in all cases.

\iiind This shows that $a \out de \imp \CONC$.

\iiind Similarly $b \out de \imp \CONC$ and $c \out de \imp \CONC$.

\iiind This $\CONC$ holds in all three cases.

\iind This shows that lsCPH implies $\CONC$, as required for part~(xiii).

\ind This proves parts~(xii,xiii).

This proves the theorem. \qed }

\defn A \i{quadrilateral cell} $\quadcell abcd$ in a plane $P$ is a cell
$\quadcell abcd \equiv ((ab,c),(bc,d),\allowbreak(cd,a),\allowbreak(da,b))$,
where $a,b,c,d \in P$, $\apart\!(a,b,c,d)$, and the following three equivalent
conditions hold:

\blob $c \sim_{ab,P} d \and d \sim_{bc,P} a \and a \sim_{cd,P} b \and b
\sim_{da,P} c$;

\blob $a \simapart_{bd,P} c \and b \simapart_{ac,P} d$;

\blob $ac \apart bd \and \exists e\ (\B(a,e,c) \and \B(b,e,d))$.

\theorem 2.80.

\item{(i)} The three conditions for a quadrilateral cell are equivalent.

\item{(ii)} Any quadrilateral cell is inhabited.

\item{(iii)} For any quadrilateral cell $\quadcell abcd$, $\quadcell abcd =
\quadcell bcda = \quadcell cdab = \quadcell dabc$.

\item{(iv)} For any quadrilateral cell $\quadcell abcd$ in a plane $P$,
\newline
$\forall l\liesin P\ (a \in l \and b \sim_{lP} d \imp c \sim_{lP} b,d \and
\forall e\from\int_P \quadcell abcd\ e \sim_{lP} b,c,d)$.

\item{(v)} For any quadrilateral cell $\quadcell abcd$ in a plane $P$,
\newline
$\forall l\liesin P\ (a \sim_{lP} b,c,d \imp \forall e\from\int_P \quadcell
abcd\ e \sim_{lP} a,b,c,d)$.

\indentedlayout{

\proof

Consider any plane $P$.

\ind (i)

\ind Consider any separate points $a,b,c,d\from P$.

\iind Suppose $c \sim_{ab,P} d$ and $d \sim_{bc,P} a$ and $a \sim_{cd,P} b$ and
$b \sim_{da,P} c$.

\iiind Since $c \sim_{ab,P} d$ and $d \sim_{bc,P} a$ theorem~2.24(ii) gives
$a \simapart_{bd,P} c$.

\iiind Since $c \sim_{ab,P} d$ and $b \sim_{da,P} c$ theorem~2.24(ii) gives
$b \simapart_{ac,P} d$.

\iind This shows that $c \sim_{ab,P} d \and d \sim_{bc,P} a \and a \sim_{cd,P} b
\and b \sim_{da,P} c \imp {a \simapart_{bd,P} c} \and b \simapart_{ac,P} d$.

\iind Suppose $a \simapart_{bd,P} c$ and $b \simapart_{ac,P} d$.

\iiind Then $a,c \out bd$, so $ac \apart bd$.

\iiind Choose a point $e\from bd$ such that $\B(a,e,c)$ and a point $e'\from
ac$ such that $\B(b,e',d)$.

\iiind Then $e,e' \in ac,bd$, so $e = e'$.

\iiind Thus $\exists e\ (\B(a,e,c) \and \B(b,e,d))$.

\iind This shows that $a \simapart_{bd,P} c \and b \simapart_{ac,P} d \imp
ac \apart bd \and \exists e\ (\B(a,e,c) \and \B(b,e,d))$.

\iind Suppose $ac \apart bd$ and $\exists e\ (\B(a,e,c) \and \B(b,e,d))$.

\iiind Choose such a point $e$.

\iiind Since $ac \apart bd$ and $e \in ac,bd$, we have $ac \meets_e bd$,

\iiind so $b \out ac$ and $a \out bd$,

\iiind so $c,d \out ab$,

\iiind so by theorem~2.17(vii) $c \sim_{ab,P} e \sim_{ab,P} d$.

\iiind Similarly $d \sim_{bc,P} a$ and $a \sim_{cd,P} b$ and $b \sim_{da,P} c$.

\iind This shows that $ac \apart bd \and \exists e\ (\B(a,e,c) \and \B(b,e,d))
\imp {c \sim_{ab,P} d} \and {d \sim_{bc,P} a} \and a \sim_{cd,P} b \and b
\sim_{da,P} c$.

\ind This shows that the three conditions are equivalent.

\medbreak

\ind (ii)

\ind Consider any quadrilateral cell $\quadcell abcd$ in $P$.

\iind Choose a point $e$ such that $\B(a,e,c)$ and $\B(b,e,d)$.

\iind Since $c \sim_{ab,P} d$, $c \out ab$,

\iind so by theorem~2.17(vii) $e \sim_{ab,P} c$.

\iind Similarly $e \sim_{bc,P} d$ and $e \sim_{cd,P} a$ and $e \sim_{da,P} b$.

\iind Thus $e \in \int_P \quadcell abcd$.

\ind This shows that any quadrilateral cell in $P$ is inhabited.

\medbreak

\ind (iii) is immediate.

\medbreak

\ind (iv)

\ind Consider any quadrilateral cell $\quadcell abcd$ in a plane $P$, and any
line $l\liesin P$, such that $a \in l$ and $b \sim_{lP} d$.

\iind Since $\quadcell abcd$ is a quadrilateral cell choose a point $f$ such
that $\B(a,f,c)$ and $\B(b,f,d)$.

\iind By theorem~2.17(vi) $f \sim_{lP} b,d$,

\iind so $f \out l$,

\iind so by theorem~2.17(vii) $c \sim_{lP} f \sim_{lP} b,d$.

\iind Consider any point $e\from\int_P \quadcell abcd$.

\iiind Then $e \sim_{ab,P} d$ and $e \sim_{da,P} b$,

\iiind so by theorem~2.79(iv) $e \sim_{lP} b,d \sim_{lP} c$.

\iind This shows that $\forall e\from\int_P \quadcell abcd\ e \sim_{lP} b,c,d$.

\ind This proves part~(iv).

\medbreak

\ind (v)

\ind Consider any quadrilateral cell $\quadcell abcd$ in a plane $P$, and
any line $l\liesin P$, such that $a \sim_{lP} b,c,d$.

\iind Since $\quadcell abcd$ is a quadrilateral cell choose a point $f$ such
that $\B(a,f,c)$ and $\B(b,f,d)$.

\iind By theorem~2.17(vi) $f \sim_{lP} a,b,c,d$.

\iind Consider any point $e\from\int_P \quadcell abcd$.

\iiind Then $e \sim_{ab,P} c$ and $e \sim_{bc,P} a$ and $e \sim_{cd,P} a$ and
$e \sim_{da,P} c$.

\iiind By theorem~2.18(ii) $f \apart e \OR e \sim_{lP} a$.

\iiind Suppose $f \apart e$.

\iiiind We have $ac \apart bd$, so $ac \meets_f bd$, so $e \out ac;bd$.

\iiiind Suppose $e \out ac$.

\iiiiind Since $b \simapart_{ac,P} d$ this implies $e \sim_{ac,P} b;d$,

\iiiiind so $e \in \int_P \tricell abc \OR e \in \int_P \tricell acd$.

\iiiiind In either case theorem~2.79(vi) gives $e \sim_{lP} a$.

\iiiind This shows that $e \out ac \imp e \sim_{lP} a$.

\iiiind Similarly $e \out bd \imp e \sim_{lP} b$.

\iiiind Thus in both cases $e \sim_{lP} a,b,c,d$.

\iiind This shows that $f \apart e \imp e \sim_{lP} a,b,c,d$.

\iiind Thus in both cases $e \sim_{lP} a,b,c,d$.

\iind This shows that $\forall e\from\int_P \quadcell abcd\
e \sim_{lP} a,b,c,d$.

\ind This proves part~(v).

This proves the theorem. \qed }

\medbreak\f
In the following definition of a pointed cell, and in the theorems that use it,
the variables $i,j,k,l$ range over $\Z_n$, the group of integers with addition
and subtraction modulo $n$, for $n \ge 2$, with the order relation $0 < 1 <
\cdots < n-1$. Define a predicate \ic{ordered} on $\Z_n$ by
$$ \ordered(i_1,i_2,\ldots i_m) \iff 0 < i_2-i_1 < i_3-i_1 < \cdots < i_m-i_1.
$$

\defn Given points $b_0,\ldots b_{n-1}$ in a plane $P$, for $n \ge 3$, such that

\blob any three of $b_0,\ldots b_{n-1}$ are contralinear,

\blob $\forall i,j,k,l\ (\ordered(i,j,k,l) \imp b_j \sim_{b_ib_l,P} b_k)$,

\medskip\f the \i{pointed cell with vertices} $b_0,\ldots b_{n-1}$ is the cell
$((b_0b_1,b_2),(b_1b_2,b_3), \ldots \newline {(b_{n-1}b_0,b_1)})$ in $P$. (We
shall say that any points $b_0,\ldots b_{n-1}$ that satisfies these conditions
\i{define a pointed cell}.) A triangular cell is a pointed cell with three
vertices; a quadrilateral cell is a pointed cell with four vertices.

\theorem 2.81. For any $n \ge 2$,

\item{(i)} $\forall i,j\ (0 < i < j \iff 0 < -j < -i)$ and
$\forall i,j\ (0 < i \le j \iff 0 < -j \le -i)$

\item{(ii)} $\forall i,j,k\ (i < j < -k \iff 0 < k \le i+k < j+k)$
and \newline $\forall i,j,k\ (i \le j < -k \iff 0 < k \le i+k \le j+k)$

\item{(iii)} $\forall i,j,k\ (i < j < k \imp 0 < i-k < j-k)$
and $\forall i,j,k\ (i \le j < k \imp 0 < i-k \le j-k)$

\item{(iv)} $\forall i,j,k\ (i \le j < k \imp j-i < k-i)$
and $\forall i,j,k\ (i \le j \le k \imp j-i \le k-i)$

\item{(v)} $\forall i,j\ (i < j \iff i < i+1 \le j \iff i \le j-1 < j \iff 0
< i+1 \le j)$

\item{(vi)} $\forall i\ (i < i+1 \iff i+1 \ne 0 \iff i < n-1)$

\item{(vi)} $\forall i_1,\ldots i_m\ (\ordered(i_1,\ldots i_m) \imp
\ne\!(i_1,\ldots i_m))$

\item{(viii)} $\forall i_1,\ldots i_m\ (\ordered(i_1,\ldots i_m) \iff
\ordered(i_1+1,\ldots i_m+1))$

\item{(ix)} $\forall i_1,\ldots i_m\ (\ordered(i_1,\ldots i_m) \iff
\ordered(i_m,i_1,\ldots i_{m-1}))$

\item{(x)} $\forall i_1,\ldots i_m\ (\ordered(i_1,i_2,\ldots i_m) \and i_1+1
\ne i_2 \imp \ordered(i_1,i_1+1,i_2,\ldots i_m) \and
\ordered(i_1,i_2-1,i_2,\ldots i_m))$

\indentedlayout{

\proof

Consider any $n \ge 2$.

\ind (i--viii) are immediate.

\ind (ix)

\ind Consider any $i_1,\ldots i_m$ such that $\ordered(i_1,\ldots i_m)$.

\iind Then $0 < i_2-i_1 < i_3-i_1 < \cdots < i_m-i_1$.

\iind Consider any $r:\set{1,\ldots m-2}$.

\iiind Then $i_r-i_1 < i_{r+1}-i_1 < i_m-i_1$,

\iiind so, by part~(iii), $(i_r-i_1)-(i_m-i_1) < (i_{r+1}-i_1)-(i_m-i_1)$,

\iiind i.e., $i_r-i_m < i_{r+1}-i_m$.

\iind This shows that $i_1-i_m < i_2-i_m < \cdots < i_{m-1}-i_m$.

\iind Also $i_1 \ne i_m$, so $0 < i_1-i_m$.

\iind Thus $\ordered(i_m,i_1,\ldots i_{m-1})$.

\ind This shows that $\forall i_1,\ldots i_m\ (\ordered(i_1,i_2,\ldots i_m)
\imp \ordered(i_m,i_1,\ldots i_{m-1}))$.

\ind Applying this $m-1$ times gives the converse.

\medbreak

\ind (x)

\ind Consider any $i_1,i_2,\ldots i_m$ such that $\ordered(i_1,i_2,\ldots i_m)$
and $i_1+1 \ne i_2$.

\iind Then $0 < i_2-i_1 < i_3-i_1 < \cdots < i_m-i_1$,

\iind so, by part~(v), $0 < 1 = (i_1+1)-i_1 \le i_2-i_1 < i_3-i_1 < \cdots <
i_m-i_1$ and $0 \le (i_2-1)-i_1 < i_2-i_1 < i_3-i_1 < \cdots < i_m-i_1$,

\iind but $i_1+1 \ne i_2$, so in fact
$0 < (i_1+1)-i_1 < i_2-i_1 < i_3-i_1 < \cdots < i_m-i_1$ and $0 < (i_2-1)-i_1 <
i_2-i_1 < i_3-i_1 < \cdots < i_m-i_1$,

\iind i.e., $\ordered(i_1,i_1+1,i_2,\ldots i_m)$ and
$\ordered(i_1,i_2-1,i_2,\ldots i_m)$.

\ind This shows that $\forall i_1,\ldots i_m\ (\ordered(i_1,i_2,\ldots i_m) \and
i_1+1 \ne i_2 \imp \ordered(i_1,i_1+1,i_2,\ldots i_m) \and
\ordered(i_1,i_2-1,i_2,\ldots i_m))$.

This proves the theorem. \qed }

\theorem 2.82. For any pointed cell $C$ in a plane $P$, with vertices
$b_0,\ldots b_{n-1}$,

\item{(i)} $\forall i,j,k,l\ (\ordered(i,j,k,l) \imp
b_i \sim_{b_kb_l,P} b_j \and b_i \sim_{b_jb_k,P} b_l \and b_k \sim_{b_ib_j,P}
b_l)$

\item{(ii)} $\forall i,j,k,l\ (\ordered(i,j,k,l) \imp
b_j \simapart_{b_ib_k,P} b_l \and b_i \simapart_{b_jb_l,P} b_k)$

\item{(iii)} $\forall i,j,k,l\ (\ordered(i,j,k,l) \imp \exists c\ (\B(b_i,c,b_k)
\and \B(b_j,c,b_l)))$

\item{(iv)} $\forall c\from P\ (c \in \int_P C \iff
\forall i,j\ (j \ne i,i+1 \imp c \sim_{b_ib_{i+1},P} b_j))$

\item{(v)} $\forall c\from\int_P C\ \forall i\ (c \apart b_i \and c \out
b_ib_{i+1})$ and $\forall c\from\ext_P C\ \forall i\ c \apart b_i$

\item{(vi)} $\forall i\ \forall c\ (\B(b_i,c,b_{i+1}) \imp c \notin \int_P
C, \ext_P C)$

\item{(vii)} $C$ is inhabited

\item{(viii)} (assuming lsCPH) $\forall i,j\ (i,i+1 \ne j,j+1 \imp \forall
a\from P\ (a \out b_ib_{i+1}; b_jb_{j+1} \OR a \in \ext_P C))$.

\indentedlayout{

\proof

Consider any pointed cell $C$ in a plane $P$, with vertices $b_0,\ldots
b_{n-1}$.

\medbreak

\ind (i)

\ind Consider any $i,j,k,l:\Z_n$ such that $\ordered(i,j,k,l)$.

\iind By theorem~2.81(ix), $\ordered(l,i,j,k)$ and $\ordered(k,l,i,j)$ and
$\ordered(j,k,l,i)$,

\iind so $b_i \sim_{b_lb_k,P} b_j$ and $b_l \sim_{b_kb_j,P} b_i$ and
$b_k \sim_{b_jb_i,P} b_l$,

\iind i.e., $b_i \sim_{b_kb_l,P} b_j$ and $b_i \sim_{b_jb_k,P} b_l$ and
$b_k \sim_{b_ib_j,P} b_l$.

\ind This shows that $\forall i,j,k,l\ (\ordered(i,j,k,l) \imp
b_i \sim_{b_kb_l,P} b_j \and b_i \sim_{b_jb_k,P} b_l \and b_k \sim_{b_ib_j,P}
b_l)$.

\medbreak

\ind (ii)

\ind Consider any $i,j,k,l:\Z_n$ such that $\ordered(i,j,k,l)$.

\iind Then $b_i,b_j,b_k$ and $b_i,b_k,b_l$ and $b_i,b_j,b_l$ are contralinear,

\iind so $b_i \apart b_j,b_k,b_l$ and $\apart\!(b_ib_j,b_ib_k,b_ib_l)$,

\iind so by theorem~2.24(i) $b_j \simapart_{b_ib_l,P} b_k \OR
b_k \simapart_{b_ib_j,P} b_l \OR b_j \simapart_{b_ib_k,P} b_l$;

\iind but $b_j \sim_{b_ib_l,P} b_k$ and by part~(i) $b_k \sim_{b_ib_j,P} b_l$;

\iind so in fact $b_j \simapart_{b_ib_k,P} b_l$.

\ind This shows that $\forall i,j,k,l\ (\ordered(i,j,k,l) \imp
b_j \simapart_{b_ib_k,P} b_l)$.

\ind Consider any $i,j,k,l:\Z_n$ such that $\ordered(i,j,k,l)$.

\iind By theorem~2.81(ix), $\ordered(l,i,j,k)$,

\iind so, by what has just been proved, $b_i \simapart_{b_jb_l,P} b_k$.

\ind This shows that $\forall i,j,k,l\ (\ordered(i,j,k,l) \imp
b_i \simapart_{b_jb_l,P} b_k)$.

\ind Thus part~(ii) is proved.

\medbreak

\ind (iii)

\ind Consider any $i,j,k,l:\Z_n$ such that $\ordered(i,j,k,l)$.

\iind By part~(ii) $b_j \simapart_{b_ib_k,P} b_l$ and $b_i \simapart_{b_jb_l,P}
b_k$,

\iind so choose a point $c\from b_ib_k$ such that $\B(b_j,c,b_l)$ and a point
$c' \from b_jb_l$ such that $\B(b_i,c',b_k)$.

\iind Then $c,c' \in b_ib_k,b_jb_l$,

\iind but since $b_i \out b_jb_l$ we have $b_ib_k \apart b_jb_l$,

\iind so in fact $c=c'$.

\iind Thus $\exists c\ (\B(b_i,c,b_k) \and \B(b_j,c,b_l))$.

\ind This shows that $\forall i,j,k,l\ (\ordered(i,j,k,l) \imp \exists c\
(\B(b_i,c,b_k) \and \B(b_j,c,b_l)))$.

\medbreak

\ind (iv)

\ind Consider any point $c\from P$.

\iind Consider any $i:\Z_n$.

\iiind Then $\forall j\ (j \ne i,i+1 \imp b_j \sim_{b_ib_{i+1},P} b_{i+2})$,

\iiind so $c \sim_{b_ib_{i+1},P} b_{i+2} \iff \forall j\ (j \ne i,i+1 \imp c
\sim_{b_ib_{i+1},P}
b_j)$.

\iind This shows that $\forall i\ (c \sim_{b_ib_{i+1},P} b_{i+2} \iff \forall
j\ (j \ne i,i+1 \imp c \sim_{b_ib_{i+1},P} b_j))$.

\iind Hence $c \in \int_P C \iff \forall i\ c \sim_{b_ib_{i+1},P} b_{i+2}
\iff \forall i,j\ (j \ne i,i+1 \imp c \sim_{b_ib_{i+1},P}
b_j)$.

\ind This shows that $\forall c\from P\ (c \in \int_P C \iff
\forall i,j\ (j \ne i,i+1 \imp c \sim_{b_ib_{i+1},P} b_j))$.

\medbreak

\ind (v)

\ind Consider any point $c \from \int_P C$ and any $i:\Z_n$.

\iind Then $c \sim_{b_ib_{i+1},P} b_{i+2}$,

\iind so $c \out b_ib_{i+1}$,

\iind so $c \apart b_i$.

\ind This shows that $\forall c\from\int_P C\ \forall i\ (c \apart b_i \and c
\out b_ib_{i+1})$.

\ind Consider any point $c \from \ext_P C$ and any $i:\Z_n$.

\iind Choose $j:\Z_n$ such that $c \simapart_{b_jb_{j+1},P} b_{j+2}$.

\iind If $i=j;j+1$ then $c \out b_jb_{j+1}$, so $c \apart b_i$.

\iind If $i \ne j,j+1$ then $c \simapart_{b_jb_{j+1},P} b_{j+2}
\sim_{b_jb_{j+1},P} b_i$, so $c \apart b_i$.

\iind Thus in either case $c \apart b_i$.

\ind This shows that $\forall c\from\ext_P C\ \forall i\ c \apart b_i$.

\medbreak

\ind (vi)

\ind Consider any $i:\Z_n$ and any point $c$ such that $\B(b_i,c,b_{i+1})$.

\iind Then $c \in b_ib_{i+1}$, so $c \notin \int_P C$.

\iind Also $b_i \out b_{i+1}b_{i+2}$, so by theorem~2.17(vii)
$c \sim_{b_{i+1}b_{i+2},P} b_i \sim_{b_{i+1}b_{i+2},P} b_{i+3}$.

\iind And $b_{i+1} \out b_{i-1}b_i$, so by theorem~2.17(vii)
$c \sim_{b_{i-1}b_i,P} b_{i+1}$.

\iind For any $j:\Z_n\sm\set{i-1,i,i+1}$, we have $b_i
\sim_{b_jb_{j+1},P} b_{i+1}$, so by theorem~2.17(vi) $c \sim_{b_jb_{j+1},P}
b_{i+1} \sim_{b_jb_{j+1},P} b_{j+2}$.

\iind Thus $c \notin \ext_P C$.

\ind This shows that $\forall i\ \forall c\ (\B(b_i,c,b_{i+1}) \imp c \notin
\int_P C, \ext_P C)$.

\medbreak

\ind (vii)

\ind The case $n = 3$ has already been done (theorem~2.79(iii)).

\ind Suppose $n > 3$.

\iind Choose a point $c$ such that $\B(b_0,c,b_1)$.

\iind Since $c \in b_0b_1$ and $b_2 \out b_0b_1$ this gives $c \apart b_2$,

\iind so choose a point $d$ such that $\B(c,d,b_2)$.

\iind Consider any $i:\Z_n\setminus\set{n-1,0,1,2}$.

\iiind Since $b_0 \sim_{b_ib_{i+1},P} b_1$ theorem~2.17(vi) gives
$c \sim_{b_ib_{i+1},P} b_0,b_1$,

\iiind so since $b_1 \sim_{b_ib_{i+1},P} b_2$ theorem~2.17(vi) gives $d
\sim_{b_ib_{i+1},P} b_2 \sim_{b_ib_{i+1},P} b_{i+2}$.

\iind This shows that $\forall i:\Z_n\sm\set{n-1,0,1,2}\ d \sim_{b_ib_{i+1},P}
b_{i+2}$.~(1)

\iind Since $b_1 \out b_{n-1}b_0$ theorem~2.17(vii) gives $c
\sim_{b_{n-1}b_0,P} b_1$.

\iind Then since $b_1 \sim_{b_{n-1}b_0,P} b_2$ theorem~2.17(vi) gives $d
\sim_{b_{n-1}b_0,P} b_1$.~(2)

\iind Since $c \in b_0b_1$ and $b_2 \out b_0b_1$ theorem~2.17(vii) gives $d
\sim_{b_0b_1,P} b_2$.~(3)

\iind Since $b_0 \out b_1b_2$ theorem~2.17(vii) gives $b_0 \sim_{b_1b_2,P} c
\sim_{b_1b_2,P} d$,

\iind so $d \sim_{b_1b_2,P} b_0 \sim_{b_1b_2,P} b_3$.~(4)

\iind Since $b_0 \sim_{b_2b_3,P} b_1$ theorem~2.17(vi) gives $c
\sim_{b_2b_3,P} b_0,b_1$,

\iind so $c \out b_2b_3$, so by theorem~2.17(vii) $d \sim_{b_2b_3,P} c
\sim_{b_2b_3,P} b_1 \sim_{b_2b_3,P} b_4$.~(5)

\iind Combining the cases (1--5) gives $\forall i:\Z_n\ d \sim_{b_ib_{i+1},P}
b_{i+2}$.

\iind Thus $d \in \int_P C$, i.e., $C$ is inhabited.

\ind This shows that if $n > 3$ then $C$ is inhabited.

\ind Thus $C$ is inhabited in general.

\medbreak

\ind (viii) (Assume the closest-point hypothesis, lsCPH.)

\ind Consider any $i,j:\Z_n$ such that $i,i+1 \ne j,j+1$ and any point $a\from
P$.

\iind Since $\apart\!(b_i,b_{i+1},b_j,b_{j+1})$ we have $a \apart
b_i,b_{i+1},b_j \OR {a \apart b_i,b_{i+1},b_{j+1}} \OR {a \apart
b_i,b_j,b_{j+1}} \OR a \apart b_{i+1},b_j,b_{j+1}$,

\iind so $a \apart b_i,b_{i+1} \OR a \apart b_j,b_{j+1}$.

\iind Suppose $a \apart b_i,b_{i+1}$.

\iiind By lsCPH choose a point $a^* \from b_ib_{i+1}$ such that $a \apart a^*
\imp a \out b_ib_{i+1}$.

\iiind Now $a \apart a^* \OR a^* \apart b_i$ and $a \apart a^* \OR a^* \apart
b_{i+1}$.

\iiind Suppose $a^* \apart b_i,b_{i+1}$.

\iiiind By axiom~2.6 $\B(a^*,b_i,b_{i+1}) \OR \B(b_i,a^*,b_{i+1}) \OR
\B(b_i,b_{i+1},a^*)$.

\iiiind Suppose $\B(a^*,b_i,b_{i+1})$.

\iiiiind Since $b_{i+1} \out b_{i-1}b_i$ theorem~2.17(viii) gives $a^*
\simapart_{b_{i-1}b_i,P} b_{i+1}$,

\iiiiind so $a^* \in \ext_P C$,

\iiiiind so by theorem~2.72(v) $a^* \apart a \OR a \in \ext_P C$,

\iiiiind so $a \out b_ib_{i+1} \OR a \in \ext_P C$.

\iiiind This shows that $\B(a^*,b_i,b_{i+1}) \imp a \out b_ib_{i+1} \OR a \in
\ext_P C$.

\iiiind Similarly $\B(b_i,b_{i+1},a^*) \imp a \out b_ib_{i+1} \OR a \in \ext_P
C$.

\iiiind Suppose $\B(b_i,a^*,b_{i+1})$.

\iiiiind Since $b_i \sim_{b_jb_{j+1},P} b_{i+1}$ this means $a^* \out
b_jb_{j+1}$,

\iiiiind so $a^* \apart a \OR a \out b_jb_{j+1}$,

\iiiiind so $a \out b_ib_{i+1}; b_jb_{j+1}$.

\iiiind This shows that $\B(b_i,a^*,b_{i+1}) \imp a \out b_ib_{i+1};
b_jb_{j+1}$.

\iiiind Thus in all three cases $a \out b_ib_{i+1}; b_jb_{j+1} \OR a \in
\ext_P C$.

\iiind This shows that $a^* \apart b_i,b_{i+1} \imp a \out b_ib_{i+1};
b_jb_{j+1} \OR a \in \ext_P C$.

\iiind Thus in all cases $a \out b_ib_{i+1}; b_jb_{j+1} \OR a \in \ext_P C$.

\iind This shows that $a \apart b_i,b_{i+1} \imp a \out b_ib_{i+1};
b_jb_{j+1} \OR a \in \ext_P C$.

\iind Similarly $a \apart b_j,b_{j+1} \imp a \out b_ib_{i+1}; b_jb_{j+1} \OR a
\in \ext_P C$.

\iind Thus in both cases $a \out b_ib_{i+1}; b_jb_{j+1} \OR a \in \ext_P C$.

\ind This shows that $\forall i,j\ (i,i+1 \ne j,j+1 \imp \forall a\from P\ (a
\out b_ib_{i+1}; b_jb_{j+1} \OR a \in \ext_P C))$.

This proves the theorem. \qed }

\theorem 2.83. For any points $b_0,b_1,\ldots b_{n-1}$ that define a pointed
cell,

\item{(i)} so do $b_1,\ldots b_{n-1},b_0$ (a cyclic permutation),

\item{(ii)} so do $b_{n-1},\ldots b_1,b_0$ (a reversal of order),

\item{(iii)} so do $b_i, b_{i+1}, \ldots b_j$, for any $i,j:\Z_n$ such that $j
\ne i,i+1$,

\item{(iv)} so do $b',b_1,b_2,\ldots b_{n-1}$, for any point $b'$ such that
$\B(b_0,b',b_1)$,

\item{(v)} so do $c,b_1,b_2,\ldots b_{n-1},d$, for any points $c,d$ such that
$\B(b_0,c,b_1)$ and \goodbreak $\B(b_{n-1},d,b_0)$.

\indentedlayout{

\proof

Consider any points $b_0,b_1,\ldots b_{n-1}$ that define a pointed cell in a
plane $P$.

\ind (i,ii,iii) are immediate.

\medbreak

\ind (iv)

\ind Consider any point $b'$ such that $\B(b_0,b',b_1)$.

\iind Relabel $b',b_1,b_2,\ldots b_{n-1}$ as $c_0,c_1,\ldots c_{n-1}$.

\iind Consider any unequal $i,j,k:\Z_n$.

\iiind If $i,j,k \ne 0$ then we already know $c_i,c_j,c_k$ are contralinear.

\iiind Suppose $k = 0$.

\iiiind If $j = 1$ then $b_i \out b_0b_1 = b_1b'$,
i.e., $c_i,c_j,c_k$ are contralinear.

\iiiind Similarly if $i = 1$ then $c_i,c_j,c_k$ are contralinear.

\iiiind If $i,j \ne 1$ then $b_0 \sim_{b_ib_j,P} b_1$, so $b' \out b_ib_j$,
i.e., $c_i,c_j,c_k$ are contralinear.

\iiiind Thus in all three cases $c_i,c_j,c_k$ are contralinear.

\iiind This shows that $k = 0 \imp c_i,c_j,c_k \cl$.

\iiind Similarly $i;j = 0 \imp c_i,c_j,c_k \cl$.

\iiind Thus in all four cases $c_i,c_j,c_k$ are contralinear.

\iind This shows that any three of $c_0,\ldots c_{n-1}$ are contralinear.

\iind Consider any $i,j,k,l:\Z_n$ such that $\ordered(i,j,k,l)$.

\iiind If $i,j,k,l \ne 0$ then we already know $c_j \sim_{c_ic_l,P} c_k$.

\iiind Suppose $i = 0$.

\iiiind Suppose $j = 1$.

\iiiiind By theorem~2.17(vii) $b' \sim_{b_jb_l,P} b_0 \simapart_{b_jb_l,P}
b_k$.

\iiiiind Also $b_0 \sim_{b_kb_l,P} b_1$,

\iiiiind so by theorem~2.17(vi) $b' \sim_{b_kb_l,P} b_j$.

\iiiind This shows that $j = 1 \imp b' \simapart_{b_jb_l,P} b_k \and b'
\sim_{b_kb_l,P} b_j$.

\iiiind Suppose $j \ne 1$.

\iiiiind By theorem~2.81(x) $\ordered(0,1,j,k,l)$,

\iiiiind so $b_0 \sim_{b_jb_l,P} b_1$,

\iiiiind so by theorem~2.17(vi) $b' \sim_{b_jb_l,P} b_1
\simapart_{b_jb_l,P} b_k$.

\iiiiind Also $b_0 \sim_{b_kb_l,P} b_1$,

\iiiiind so by theorem~2.17(vi) $b' \sim_{b_kb_l,P} b_1 \sim_{b_kb_l,P} b_j$.

\iiiind This shows that $j \ne 1 \imp b' \simapart_{b_jb_l,P} b_k \and b'
\sim_{b_kb_l,P} b_j$.

\iiiind Thus in both cases $b' \simapart_{b_jb_l,P} b_k \and b'
\sim_{b_kb_l,P} b_j$,

\iiiind so by theorem~2.24(ii) $b_j \sim_{b'b_l,P} b_k$,

\iiiind i.e., $c_j \sim_{c_ic_l,P} c_k$.

\iiind This shows that $i = 0 \imp c_j \sim_{c_ic_l,P} c_k$.

\iiind Suppose $j = 0$.

\iiiind Suppose $k = 1$.

\iiiiind Then $b_0 \sim_{b_ib_l,P} b_1$,

\iiiiind so by theorem~2.17(vi) $b' \sim_{b_ib_l,P} b_1$,

\iiiiind i.e., $c_j \sim_{c_ic_l,P} c_k$.

\iiiind This shows that $k = 1 \imp c_j \sim_{c_ic_l,P} c_k$.

\iiiind Suppose $k \ne 1$.

\iiiiind By theorem~2.81(x) $\ordered(i,0,1,k,l)$,

\iiiiind so $b_0 \sim_{b_ib_l,P} b_1 \sim_{b_ib_l,P} b_k$,

\iiiiind so by theorem~2.17(vi) $b' \sim_{b_ib_l,P} b_k$,

\iiiiind i.e., $c_j \sim_{c_ic_l,P} c_k$.

\iiiind This shows that $k \ne 1 \imp c_j \sim_{c_ic_l,P} c_k$.

\iiiind Thus in both cases $c_j \sim_{c_ic_l,P} c_k$.

\iiind This shows that $j = 0 \imp c_j \sim_{c_ic_l,P} c_k$.

\iiind Suppose $k = 0$.

\iiiind Suppose $l = 1$.

\iiiiind By theorem~2.17(vii) $b_j \sim_{b_ib_1,P} b_0 \sim_{b_ib_1,P} b'$,

\iiiiind i.e., $c_j \sim_{c_ic_l,P} c_k$.

\iiiind This shows that $l = 1 \imp c_j \sim_{c_ic_l,P} c_k$.

\iiiind Suppose $l \ne 1$.

\iiiiind By theorem~2.81(x) $\ordered(i,j,0,1,l)$,

\iiiiind so $b_j \sim_{b_ib_l,P} b_1 \sim_{b_ib_l,P} b_0$,

\iiiiind so by theorem~2.17(vi) $b_j \sim_{b_ib_l,P} b'$,

\iiiiind i.e., $c_j \sim_{c_ic_l,P} c_k$.

\iiiind This shows that $l \ne 1 \imp c_j \sim_{c_ic_l,P} c_k$.

\iiiind Thus in both cases $c_j \sim_{c_ic_l,P} c_k$.

\iiind This shows that $k = 0 \imp c_j \sim_{c_ic_l,P} c_k$.

\iiind Suppose $l = 0$.

\iiiind Suppose $i = 1$.

\iiiiind Then $b_j \sim_{b_0b_1,P} b_k$ and $b_0b_1 = b_1b'$,

\iiiiind so $b_j \sim_{b_1b',P} b_k$, i.e.,
$c_j \sim_{c_ic_l,P} c_k$.

\iiiind This shows that $i = 1 \imp c_j \sim_{c_ic_l,P} c_k$.

\iiiind Suppose $i \ne 1$.

\iiiiind By theorem~2.81(x) $\ordered(i,j,k,0,1)$,

\iiiiind so $b_0 \sim_{b_ib_k,P} b_1$,

\iiiiind so by theorem~2.17(vi) $b' \sim_{b_ib_k,P} b_1
\simapart_{b_ib_k,P} b_j$.

\iiiiind Also $b_0 \sim_{b_ib_j,P} b_1$,

\iiiiind so by theorem~2.17(vi) $b' \sim_{b_ib_j,P} b_1
\sim_{b_ib_j,P} b_k$.

\iiiiind Then by theorem~2.24(ii) $b_j \sim_{b_ib',P} b_k$,

\iiiiind i.e., $c_j \sim_{c_ic_l,P} c_k$.

\iiiind This shows that $i \ne 1 \imp c_j \sim_{c_ic_l,P} c_k$.

\iiiind Thus in both cases $c_j \sim_{c_ic_l,P} c_k$.

\iiind This shows that $l = 0 \imp c_j \sim_{c_ic_l,P} c_k$.

\iiind Thus in all five cases $c_j \sim_{c_ic_l,P} c_k$.

\iind This shows that $\forall i,j,k,l:\Z_n\ (\ordered(i,j,k,l) \imp c_j
\sim_{c_ic_l,P} c_k)$.

\iind Thus $c_0,\ldots c_{n-1}$ define a pointed cell.

\ind This proves part~(iv).

\medbreak

\ind (v)

\ind Consider any points $c,d$ such that $\B(b_0,c,b_1)$ and
$\B(b_{n-1},d,b_0)$.

\iind Note that by part~(iv) $c,b_1,b_2,\ldots b_{n-1}$ define a pointed
cell,~(1)

\iind and by parts~(i,ii,iv) so do $d,b_1,b_2,\ldots b_{n-1}$.~(2)

\iind Since $b_0,b_1,\ldots b_{n-1}$ define a pointed cell,

\iind by parts~(i,iv) so do $d,b_0,b_1,\ldots b_{n-2}$,

\iind hence by parts~(i,iv) so do $c,b_1,\ldots b_{n-2},d$.~(3)

\iind Also, since $b_0,b_1,b_2,\ldots b_{n-1}$ define a pointed cell,

\iind by parts~(ii,i) so do $b_1,b_0,b_{n-1},\ldots b_2$,

\iind hence by part~(iv) so do $c,b_0,b_{n-1},\ldots b_2$,

\iind hence by parts~(i,iv) so do $d,b_{n-1},\ldots b_2,c$,

\iind hence by parts~(ii,i) so do $d,c,b_2,\ldots b_{n-1}$.~(4)

\iind Next we show any three of $c,b_1,b_2,\ldots b_{n-1},d$ are contralinear.

\iind We know any three of $b_1,\ldots b_{n-1}$ are contralinear.

\iind By (1), $c$ and any two of $b_1,\ldots b_{n-1}$ are contralinear.

\iind By (2), $d$ and any two of $b_1,\ldots b_{n-1}$ are contralinear.

\iind By (3), $c,d$ and any one of $b_1,\ldots b_{n-2}$ are contralinear.

\iind By (4), $c,d,b_{n-1}$ are contralinear.

\iind Thus any three of $c,b_1,b_2,\ldots b_{n-1},d$ are contralinear.

\iind Relabel the points $c,b_1,b_2,\ldots b_{n-1},d$ as $c_0,c_1,c_2,\ldots
c_n$.

\iind Throughout this argument we shall use the \ic{$\ordered$} relation
defined on $\Z_{n+1} = \set{0,1,\ldots n}$. Its restriction to $\Z_n =
\set{0,1,\ldots n-1}$ is the \ic{$\ordered$} relation on $\Z_n$. (To avoid
confusion between $\Z_{n+1}$ and $\Z_n$ we shall not use any modular
arithmetic.)

\iind Consider any $i,j,k,l:\Z_{n+1}$ such that $\ordered(i,j,k,l)$.

\iiind If $i,j,k,l \ne 0,n$ then we already know $b_j \sim_{b_ib_l,P} b_k$,
i.e., $c_j \sim_{c_ic_l,P} c_k$.

\iiind Next we consider cases in which one of $i,j,k,l$ equals $0$ or $n$.

\iiind Suppose $i=0$ and $j,k,l \ne n$.

\iiiind Then by (1) $b_j \sim_{cb_l,P} b_k$,

\iiiind i.e., $c_j \sim_{c_ic_l,P} c_k$.

\iiind This shows that $i=0 \and j,k,l \ne n \imp c_j \sim_{c_ic_l,P} c_k$.

\iiind Similarly the hypotheses $j=0 \and i,k,l \ne n$ and $k=0 \and i,j,l \ne
n$ and $l=0 \and i,j,k \ne n$ imply $c_j \sim_{c_ic_l,P} c_k$.

\iiind Suppose $i=n$ and $j,k,l \ne 0$.

\iiiind By theorem~2.81(x) $\ordered(n,0,j,k,l)$, so $\ordered(0,j,k,l)$,

\iiiind so by (2) $b_j \sim_{db_l,P} b_k$,

\iiiind i.e., $c_j \sim_{c_ic_l,P} c_k$.

\iiind This shows that $i=n \and j,k,l \ne 0 \imp c_j \sim_{c_ic_l,P} c_k$.

\iiind Similarly the hypotheses $j=n \and i,k,l \ne 0$ and $k=n \and i,j,l \ne
0$ and $l=n \and i,j,k \ne 0$ imply $c_j \sim_{c_ic_l,P} c_k$.

\iiind Next we consider cases in which two of $i,j,k,l$ equal $0$ or $n$.

\iiind Suppose $i=n$ and $j=0$.

\iiiind Suppose $l=n-1$.

\iiiiind By theorem~2.17(vii), $c \sim_{b_{n-1}b_0,P} b_1 \sim_{b_{n-1}b_0,P}
b_k$,

\iiiiind but $b_{n-1}b_0 = db_l$, so $c \sim_{db_l,P} b_k$.

\iiiind This shows that $l=n-1 \imp c \sim_{db_l,P} b_k$.

\iiiind Suppose $l \ne n-1$.

\iiiiind Since $\ordered(n,0,k,l)$ theorem~2.81(x) gives
$\ordered(n-1,n,0,k,l)$,

\iiiiind so $\ordered(n-1,0,k,l)$, so $k \ne n-1$.

\iiiiind Thus, by (3), $c \sim_{db_l,P} b_k$.

\iiiind This shows that $l \ne n-1 \imp c \sim_{db_l,P} b_k$.

\iiiind Thus in both cases $c \sim_{db_l,P} b_k$.

\iiiind i.e., $c_j \sim_{c_ic_l,P} c_k$.

\iiind This shows that $i=n \and j=0 \imp c_j \sim_{c_ic_l,P} c_k$.

\iiind Suppose $j=n$ and $k=0$.

\iiiind Suppose $i \ne n-1$.

\iiiiind Since $\ordered(i,n,0,l)$ theorem~2.81(x) gives
$\ordered(i,n-1,n,0,l)$, so $\ordered(i,n-1,0,l)$, so $l \ne n-1$.

\iiiiind Thus, by (3), $d \sim_{b_ib_l,P} c$.

\iiiind This shows that $i \ne n-1 \imp d \sim_{b_ib_l,P} c$.

\iiiind Suppose $l \ne 1$.

\iiiiind Since $\ordered(i,n,0,l)$ theorem~2.81(x) gives
$\ordered(i,n,0,1,l)$, so $\ordered(i,n,0,1)$, so $i \ne 1$.

\iiiiind Thus, by (4), $d \sim_{b_ib_l,P} c$.

\iiiind This shows that $l \ne 1 \imp d \sim_{b_ib_l,P} c$.

\iiiind By theorem~2.17(vii) $d \sim_{b_{n-1}b_1,P} b_0 \sim_{b_{n-1}b_1,P} c$.

\iiiind Thus in all cases $d \sim_{b_ib_l,P} c$,

\iiiind i.e., $c_j \sim_{c_ic_l,P} c_k$.

\iiind This shows that $j=n \and k=0 \imp c_j \sim_{c_ic_l,P} c_k$.

\iiind Suppose $k=n$ and $l=0$.

\iiiind Suppose $i=1$.

\iiiiind Using theorem~2.17(vii), $b_j \sim_{b_0b_1,P} b_{n-1}
\sim_{b_0b_1,P} d$,

\iiiiind but $b_0b_1 = b_ic$, so $b_j \sim_{b_ic,P} d$.

\iiiind This shows that $i=1 \imp b_j \sim_{b_ic,P} d$.

\iiiind Suppose $i \ne 1$.

\iiiiind Since $\ordered(i,j,n,0)$ theorem~2.81(x) gives $\ordered(i,j,n,0,1)$,
so $\ordered(i,j,0,1)$, so $j \ne 1$,

\iiiiind so, by (4), $b_j \sim_{b_ic,P} d$.

\iiiind This shows that $i \ne 1 \imp b_j \sim_{b_ic,P} d$.

\iiiind Thus in both cases $b_j \sim_{b_ic,P} d$,

\iiiind i.e., $c_j \sim_{c_ic_l,P} c_k$.

\iiind This shows that $k=n \and l=0 \imp c_j \sim_{c_ic_l,P} c_k$.

\iiind Suppose $l=n$ and $i=0$.

\iiiind Now $b_{n-1} \out b_0b_1 = b_0c$,

\iiiind so $c \out b_{n-1}b_0 = b_0d = b_{n-1}d$,

\iiiind so $b_0,b_{n-1} \out cd$,

\iiiind so $d \out b_0c = b_1c$,

\iiiind so $b_1 \out cd$.

\iiiind Thus $b_1 \simapart_{cd,P} b_0 \simapart_{cd,P} b_{n-1}$.

\iiiind By (3), $b_1 \sim_{cd,P} b_2,\ldots b_{n-2}$.

\iiiind So $b_1 \sim_{cd,P} b_2,\ldots b_{n-1}$,

\iiiind so $b_j \sim_{cd,P} b_k$,

\iiiind i.e., $c_j \sim_{c_ic_l,P} c_k$.

\iiind This shows that $l=n \and i=0 \imp c_j \sim_{c_ic_l,P} c_k$.

\iiind Since $\ordered(i,j,k,l)$ this covers all cases in which two of
$i,j,k,l$ equal $0$ or $n$.

\iiind Thus in all cases $c_j \sim_{c_ic_l,P} c_k$.

\iind This shows that $\forall i,j,k,l:\Z_{n+1}\ (\ordered(i,j,k,l) \imp
c_j \sim_{c_ic_l,P} c_k)$.

\iind Thus $c,b_1,b_2,\ldots b_{n-1},d$ define a pointed cell.

\ind This proves part~(v).

This proves the theorem. \qed }

\theorem 2.84. For any pointed cells $C,D$ in a plane, where $C$ has vertices
$b_0,\ldots b_{m-1}$ and $D$ has vertices $c_0,\ldots c_{n-1}$, if $C=D$ then
$m=n$ and
$$ \exists k:\Z_m\ \forall i:\Z_m\ b_i = c_{k+i} \, \OR \,
\exists k:\Z_m\ \forall i:\Z_m\ b_i = c_{k+1-i}. $$

\indentedlayout{

\proof

Consider any such cells $C,D$ in a plane $P$.

\ind By theorem~2.82(vii) $C$ and $D$ are inhabited,

\ind so they have the same interior and, by theorem~2.75(v), the same exterior.

\ind $C$ has construction lines $l_0 = b_0b_1$, $l_1 = b_1b_2$, \dots $l_{m-1}
= b_{m-1}b_0$.

\ind $D$ has construction lines $m_0 = c_0c_1$, $m_1 = c_1c_2$, \dots $m_{n-1}
= c_{n-1}c_0$.

\ind In this proof the variable $i$ ranges over $\Z_m$ and $j$ ranges over
$\Z_n$.

\ind Consider any $j$.

\iind Suppose $m_j \apart l_0,\ldots l_{m-1}$.

\iiind By theorem~2.8(iii) choose a point $d$ such that $\B(b_j,d,b_{j+1})$
and $d \out l_0,\ldots l_{m-1}$.

\iiind Then by theorem~2.72(viii) $d \in \int_P C \OR d \in \ext_P C$.

\iiind On the other hand, since $\B(b_j,d,b_{j+1})$, theorem~2.82(vi) rules out
both $d \in \int_P D$ and $d \in \ext_P D$.

\iiind This is a contradiction.

\iind This rules out $m_j \apart l_0,\ldots l_{m-1}$.

\iind Since ${\apart\!(l_0,\ldots l_{m-1})}$, choose $i$ by theorem~0.3 such
that $m_j \apart l_0,\ldots \widehat{l_i}, \ldots l_{m-1}$.

\iind Then $m_j = l_i$.

\iind Thus $\exists i\ m_j = l_i$.

\ind This shows that $\forall j\ \exists i\ m_j = l_i$.

\ind Similarly $\forall i\ \exists j\ l_i = m_j$.

\ind Since $\apart\!(l_0,\ldots l_{m-1})$ and $\apart\!(m_0,\ldots m_{n-1})$,
this implies $m=n$.

\ind Consider any $i$.

\iind Choose $j$ such that $l_i = m_j$.

\iind Suppose $b_i \apart c_j,c_{j+1}$.

\iiind Then $\B(b_i,c_j,c_{j+1}) \OR \B(c_j,b_i,c_{j+1}) \OR
\B(c_j,c_{j+1},b_i)$.

\iiind If $\B(b_i,c_j,c_{j+1})$ then since $m_{j-1} \apart m_j$ we have
$b_i \simapart_{m_{j-1}P} c_{j+1}$, so $b_i \in \ext_P D$, so $b_i \in \ext_P
C$, which contradicts theorem~2.82(v).

\iiind Similarly $\B(c_j,c_{j+1},b_i)$ is false.

\iiind Suppose $\B(c_j,b_i,c_{j+1})$.

\iiiind Since $b_i \apart b_{i+1}$ theorem~2.1(v) gives $\B(c_j,b_i,b_{i+1})
\OR \B(b_{i+1},b_i,c_{j+1})$.

\iiiind If $\B(c_j,b_i,b_{i+1})$ then since $l_{i-1} \apart l_i$ we have
$c_j \simapart_{l_{i-1}P} b_{i+1}$, so $c_j \in \ext_P C$, so $c_j \in \ext_P
D$, which contradicts theorem~2.82(v).

\iiiind Similarly $\B(b_{i+1},b_i,c_{j+1})$ is false.

\iiiind So this case is impossible.

\iiind This rules out $\B(c_j,b_i,c_{j+1})$.

\iiind Thus all cases are excluded.

\iind This rules out $b_i \apart c_j,c_{j+1}$.

\iind On the other hand, since $c_j \apart c_{j+1}$ we have $b_i \apart
c_j;c_{j+1}$.

\iind So $b_i = c_{j+1};c_j$, respectively.

\iind Similarly we show $b_{i+1} = c_{j+1};c_j$.

\iind Thus $(b_i = c_j \and b_{i+1} = c_{j+1}) \OR (b_i = c_{j+1} \and b_{i+1}
= c_j)$.

\iind Thus $\exists j\ ((b_i = c_j \and b_{i+1} = c_{j+1}) \OR
(b_i = c_{j+1} \and b_{i+1} = c_j))$.

\ind This shows that $\forall i\ \exists j\ ((b_i = c_j \and b_{i+1} = c_{j+1})
\OR (b_i = c_{j+1} \and b_{i+1} = c_j))$.~$(*)$

\ind Choose $k:\Z_m$ such that $(b_0 = c_k \and b_1 = c_{k+1}) \OR
(b_0 = c_{k+1} \and b_1 = c_k)$.

\ind Suppose $b_0 = c_k \and b_1 = c_{k+1}$.

\iind Define an inductive hypothesis, $P_r$, for any $r:\set{1,\ldots m-1}$, as
$b_0 = c_k \and b_1 = c_{k+1} \and \cdots \and b_r = c_{k+r}$.

\iind $P_1$ is true by hypothesis.

\iind Consider any $r:\set{1,\ldots m-2}$ such that $P_r$ holds.

\iiind By $(*)$ choose $j$ such that $(b_r = c_j \and b_{r+1} = c_{j+1})
\OR (b_r = c_{j+1} \and b_{r+1} = c_j)$.

\iiind The second disjunct is impossible, since $b_r = c_{k+r}$ and $b_{r+1}
\apart b_{r-1} = c_{k+r-1}$.

\iiind So $j=k+r$ and $b_{r+1} = c_{k+r+1}$.

\iiind Thus $P_{r+1}$ holds.

\iind This shows that $\forall r:\set{1,\ldots m-2}\ (P_r \imp P_{r+1})$.

\iind Hence by induction $P_{m-1}$ holds,

\iind i.e., $\forall i\ b_i = c_{k+i}$.

\iind Thus $\exists k\ \forall i\ b_i = c_{k+i}$.

\ind This shows that $b_0 = c_k \and b_1 = c_{k+1} \imp
\exists k\ \forall i\ b_i = c_{k+i}$.

\ind Similarly $b_0 = c_{k+1} \and b_1 = c_k \imp
\exists k\ \forall i\ b_i = c_{k+1-i}$.

\ind Thus $\exists k\ \forall i\ b_i = c_{k+i} \, \OR \,
\exists k\ \forall i\ b_i = c_{k+1-i}$.

This proves the theorem. \qed }

\defn A \i{polygon} in a plane $P$ is a sequence $(C_1,\ldots C_m)$ of cells in
$P$, with $m \ge 1$. $\poly(P)$ is the class of polygons in $P$. The
\i{interior}, $\in \int_P$, and \i{exterior}, $\in \ext_P$, relations between a
point $a\from P$ and a polygon in $P$ is defined by
$$\eqalign{
a \in \int_P\, (C_1,\ldots C_m) &\iff a \in \int_P C_1 \OR \cdots \OR a \in
\int_P
C_m \cr
a \in \ext_P\, (C_1,\ldots C_m) &\iff a \in \ext_P C_1 \and \cdots \and a \in
\ext_P C_m
}$$
with negated relations $\notin \int_P$ and $\notin \ext_P$.

Equality, apartness and order relations for polygons in $P$ are defined by
$$\eqalign{
U \apart V &\iff \exists a\ ((a \in \int_P U \and a \in \ext_P V) \OR
(a \in \ext_P U \and a \in \int_P V)) \cr
U = V &\iff \NOT\, U \apart V \cr
U \subsetll V &\iff \exists a\ (a \in \ext_P U \and a \in \int_P V) \cr
U \subseteq V &\iff \forall a\from \int_P U\ \forall C:\cell(P)\ (a \in \int_P
C \imp \exists b\from \int_P C\ b \in \int_P V) \cr
U \subset V &\iff U \subseteq V \and U \subsetll V
}$$
for any polygons $U,V$ in $P$.

The \i{construction lines} of a polygon $U \equiv (C_1,\ldots C_m)$ are all
those of the cells $C_1,\ldots C_m$ together: $\conlines(U) \equiv
\conlines(C_1) \cup \cdots \cup \conlines(C_m)$.

\theorem 2.85. For any plane $P$,

\item{(i)} $(\poly(P),=,\apart,\subsetll,\subseteq,\subset)$ is a partially
ordered set

\item{(ii)} $\forall(C_1,\ldots C_m),(D_1,\ldots D_n):\poly(P)\
((C_1,\ldots C_m) \subsetll (D_1,\ldots D_n) \imp ({m \ne n} \OR (m = n \and
{\bigvee_{i=1}^m C_i \subsetll D_i})))$

\item{(iii)} $\forall U:\poly(P)\ \forall a\ (a \in \int_P U \OR a \in \ext_P U
\imp a \in P)$

\item{(iv)} $\forall U:\poly(P)\ \forall a,b\from P\ (a \in \int_P U \imp a
\apart b \OR b \in \int_P U)$

\item{(v)} $\forall U:\poly(P)\ \forall a,b\from P\ (a \in \ext_P U \imp a
\apart b \OR b \in \ext_P U)$

\item{(vi)} $\forall U:\poly(P)\ \forall a\ \NOT(a \in \int_P U \and a
\in \ext_P U)$

\item{(vii)} $\forall U,V:\poly(P)\ (\forall a\ (a \in \int_P U \imp a
\in \int_P V) \imp U \subseteq V)$

\item{(viii)} $\forall U:\poly(P)\ \forall a\from P\ (a \out l_1,\ldots l_N \imp
a \in \int_P U \OR a \in \ext_P U)$, where $\conlines(U) \equiv (l_1,\ldots
l_N)$

\item{(ix)} $\forall U:\poly(P)\ \forall^\#a,c\from P\ (a \in \int_P U \imp
\exists b\ (\B(a,b,c) \and b \in \int_P U \and \forall d\ (\B(a,d,b) \imp {d
\in \int_P U})))$

\item{(x)} $\forall U:\poly(P)\ \forall^\#a,c\from P\ (a \in \ext_P U \imp
\exists b\ (\B(a,b,c) \and b \in \ext_P U \and \forall d\ (\B(a,d,b) \imp {d
\in \ext_P U})))$

\item{(xi)} $\forall U:\poly(P)\ \forall a\from\ext_P U\ \exists C:\cell(P)\
(a \in \int_P C \and \forall b\from\int_P C\ b \in \ext_P U)$

\item{(xii)} $\forall U,V:\poly(P)\ \forall a\from\int_P U\ \exists b\from\int_P
U\ (b \in \int_P V \OR b \in \ext_P V)$

\item{(xiii)} $\forall C,D:\cell(P)\ (C \subsetll D \iff (C) \subsetll (D))$
and $\forall C,D:\cell(P)\ (C \subseteq D \iff (C) \subseteq (D))$

\indentedlayout{

\proof (I shall prove part~(i) after (ii--xii).)

Consider any plane $P$.

\ind (ii)

\ind Consider any polygons $U \equiv (C_1,\ldots C_m)$ and $V \equiv
(D_1,\ldots D_n)$ in $P$ such that $U \subsetll V$.

\iind Then $\exists a\ (a \in \ext_P U \and a \in \int_P V)$.

\iind Choose such a point $a$.

\iind Suppose $m = n$.

\iiind Choose $i:\set{1,\ldots m}$ such that $a \in \int_P D_i$.

\iiind However, $a \in \ext_P C_i$,

\iiind so $\exists a\ (a \in \ext_P C_i \and a \in \int_P D_i)$,

\iiind i.e., $C_i \subsetll D_i$.

\iiind Thus $\bigvee_{i=1}^m C_i \subsetll D_i$.

\iind This shows that $m = n \imp
\bigvee_{i=1}^m C_i \subsetll D_i$.

\iind So $m \ne n \OR (m = n \and {\bigvee_{i=1}^m C_i \subsetll
D_i})$.

\ind This shows that $\forall(C_1,\ldots C_m),(D_1,\ldots D_n):\poly(P)\
((C_1,\ldots C_m) \subsetll (D_1,\ldots D_n) \imp ({m \ne n} \OR (m = n \and
{\bigvee_{i=1}^m C_i \subsetll D_i})))$.

\medbreak

\ind (iii)

\ind Consider any polygon $U\equiv(C_1,\ldots C_m)$ in $P$ and any point $a$.

\iind Suppose $a \in \int_P U$.

\iiind Choose $i:\set{1,\ldots m}$ such that $a \in \int_P C_i$.

\iiind By theorem~2.72(iii) $a \in P$.

\iind This shows that $a \in \int_P U \imp a \in P$.

\iind Suppose $a \in \ext_P U$.

\iiind Then $a \in \ext_P C_1$,

\iiind so by theorem~2.72(iii) $a \in P$.

\iind This shows that $a \in \ext_P U \imp a \in P$.

\iind Hence $a \in \int_P U \OR a \in \ext_P U \imp a \in P$.

\ind This shows that $\forall U:\poly(P)\ \forall a\ (a \in \int_P U \OR a \in
\ext_P U \imp a \in P)$.

\medbreak

\ind (iv)

\ind Consider any polygon $U\equiv(C_1,\ldots C_m)$ in $P$ and any points
$a,b\from P$ such that $a \in \int_P U$.

\iind Choose $i:\set{1,\ldots m}$ such that $a \in \int_P C_i$.

\iind By theorem~2.72(iv) $a \apart b \OR b \in \int_P C_i$,

\iind so $a \apart b \OR b \in \int_P U$.

\ind This shows that $\forall U:\poly(P)\ \forall a,b\from P\ (a \in \int_P U
\imp a \apart b \OR b \in \int_P U)$.

\medbreak

\ind (v)

\ind Consider any polygon $U\equiv(C_1,\ldots C_m)$ in $P$ and any points
$a,b\from P$ such that $a \in \ext_P U$.

\iind Then, for every $i:\set{1,\ldots m}$, $a \in \ext_P C_i$,

\iind so, for every $i:\set{1,\ldots m}$, by theorem~2.72(v) $a \apart b \OR
b \in \ext_P C_i$,

\iind so $a \apart b \OR \bigwedge_{i=1}^m b \in \ext_P C_i$,

\iind i.e., $a \apart b \OR b \in \ext_P U$.

\ind This shows that $\forall U:\poly(P)\ \forall a,b\from P\ (a \in \ext_P U
\imp a \apart b \OR b \in \ext_P U)$.

\medbreak

\ind (vi)

\ind Consider any polygon $U\equiv(C_1,\ldots C_m)$ in $P$ and any point $a$
such that $a \in \int_P U$ and $a \in \ext_P U$.

\iind Choose $i:\set{1,\ldots m}$ such that $a \in \int_P C_i$.

\iind But $a \in \ext_P C_i$,

\iind so this contradicts theorem~2.72(vii).

\ind This shows that $\forall U:\poly(P)\ \forall a\ \NOT(a \in \int_P U \and a
\in \ext_P U)$.

\medbreak

\ind (vii)

\ind Consider any polygons $U,V$ in $P$ such that
$\forall a\ (a \in \int_P U \imp a \in \int_P V)$.

\iind Consider any point $a \from \int_P U$ and any cell $C$ in $P$ such that
$a \in \int_P C$.

\iiind Then $a \in \int_P V$,

\iiind so (choosing $b \equiv a$) $\exists b\from\int_P C\ b \in \int_P V$.

\iind This shows that $\forall a \from \int_P U\ \forall C:\cell(P)\
(a \in \int_P C \imp {\exists b\from\int_P C\ b \in \int_P V})$,

\iind i.e., $U \subseteq V$.

\ind This shows that $\forall U,V:\poly(P)\ (\forall a\ (a \in \int_P U \imp a
\in \int_P V) \imp U \subseteq V)$.

\medbreak

\ind (viii)

\ind Consider any polygon $U\equiv (C_1,\ldots C_m)$ in $P$, with construction
lines $l_1,\ldots l_N$, and any point $a\from P$ such that $a \out l_1,\ldots
l_N$.

\iind For every $i:\set{1,\ldots m}$, by theorem~2.72(viii), $a \in \int_P C_i
\OR a \in \ext_P C_i$,

\iind so $\bigvee_{i=1}^m a \in \int_P C_i \OR \bigwedge_{i=1}^m a \in \ext_P
C_i$,

\iind i.e., $a \in \int_P U \OR a \in \ext_P U$.

\ind This shows that $\forall U:\poly(P)\ \forall a\from P\ (a \out l_1,\ldots
l_N \imp a \in \int_P U \OR a \in \ext_P U)$.

\medbreak

\ind (ix)

\ind Consider any polygon $U\equiv(C_1,\ldots C_m)$ in $P$ and any separate
points $a,c\from P$ such that $a \in \int_P U$.

\iind Choose $i:\set{1,\ldots m}$ such that $a \in \int_P C_i$.

\iind By theorem~2.72(x) choose a point $b$ such that $\B(a,b,c)$ and $b
\in \int_P C_i$.

\iind Then $b \in P$ and $b \in \int_P U$,

\iind and by theorem~2.72(ix) $\forall d\ (\B(a,d,b) \imp d \in \int_P C_i)$,

\iind so $\forall d\ (\B(a,d,b) \imp d \in \int_P U)$.

\iind Thus $\exists b\ (\B(a,b,c) \and {b \in \int_P U} \and \forall d\
(\B(a,d,b) \imp d \in \int_P U))$.

\ind This shows that $\forall U:\poly(P)\ \forall^\#a,c\from P\ (a \in \int_P U
\imp \exists b\ (\B(a,b,c) \and {b \in \int_P U} \and \forall d\ (\B(a,d,b) \imp
d \in \int_P U)))$.

\medbreak

\ind (x)

\ind Consider any polygon $U\equiv(C_1,\ldots C_m)$ in $P$ and any separate
points $a,c\from P$ such that $a \in \ext_P U$.

\iind Then $a \in \ext_P C_1 \and \cdots \and a \in \ext_P C_m$.

\iind Define an inductive hypothesis $P_r$, for any $r:\set{0,\ldots m}$, as
$\exists b\ \bigl(\B(a,b,c) \and {\bigwedge_{i=1}^r b \in \ext_P C_i} \and
\forall d\ \bigl(\B(a,d,b) \imp \bigwedge_{i=1}^r d \in \ext_P C_i\bigr)\bigr)$.

\iind It is immediate that $P_0$ holds.

\iind Consider any $r:\set{0,\ldots m-1}$ such that $P_r$ holds.

\iiind Choose a point $b$ such that $\B(a,b,c)$ and $\bigwedge_{i=1}^r
b \in \ext_P C_i$ and $\forall d\ \bigl( \B(a,d,b) \imp \bigwedge_{i=1}^r\ d \in
\ext_P C_i \bigr)$.

\iiind By theorem~2.72(xi) choose a point $b'$ such that $\B(a,b',b)$ and $b'
\in \ext_P C_{r+1}$ and $\forall d\ (\B(a,d,b') \imp d \in \ext_P C_{r+1})$.

\iiind Then $\B_4(a,b',b,c)$, so $\B(a,b',c)$.

\iiind Also $\bigwedge_{i=1}^{r+1} b' \in \ext_P C_i$.

\iiind Consider any point $d$ such that $\B(a,d,b')$.

\iiiind Then $\B_4(a,d,b',b)$, so $\B(a,d,b)$,

\iiiind so $\bigwedge_{i=1}^{r+1} d \in \ext_P C_i$.

\iiind This shows that $\forall d\ \bigl( \B(a,d,b') \imp
\bigwedge_{i=1}^{r+1} d \in \ext_P C_i \bigr)$.

\iiind Thus $P_{r+1}$ holds.

\iind This shows that $\forall r:\set{0,\ldots m-1}\ (P_r \imp P_{r+1})$.

\iind Hence by induction $P_m$ holds,

\iind i.e., $\exists b\ (\B(a,b,c) \and {b \in \ext_P U} \and \forall d\
(\B(a,d,b) \imp d \in \ext_P U))$.

\ind This shows that $\forall U:\poly(P)\ \forall^\#a,c\from P\ (a \in \ext_P U
\imp \exists b\ (\B(a,b,c) \and {b \in \ext_P U} \and \forall d\ (\B(a,d,b)
\imp d \in \ext_P U)))$.

\medbreak

\ind (xi)

\ind Consider any polygon $U\equiv(C_1,\ldots C_m)$ in $P$ and any point
$a\from\ext_P U$.

\iind Then $a \in \ext_P C_1 \and \cdots \and a \in \ext_P C_m$.

\iind By theorem~2.72(xii) choose cells $D_1,\ldots D_m$ in $P$ such that, for
each $i:\set{1,\ldots m}$, $a \in \int_P D_i$ and $\forall b\from\int_P D_i\ b
\in \ext_P C_i$.

\iind Define a cell $C \equiv D_1 \cap \cdots \cap D_m$ in $P$.

\iind By theorem~2.72(xvi) $a \in \int_P C$ and $\forall b\from\int_P C\ b
\in \ext_P U$.

\iind Thus $\exists C:\cell(P)\ (a \in \int_P C \and \forall b\from\int_P C\ b
\in \ext_P U)$.

\ind This shows that $\forall U:\poly(P)\ \forall a\from\ext_P U\ \exists
C:\cell(P)\ (a \in \int_P C \and \forall b\from\int_P C\ b \in \ext_P U)$.

\medbreak

\ind (xii)

\ind Consider any polygons $U,V$ in $P$ and any point $a\from\int_P U$.

\iind $V$ has construction lines $m_1,\ldots m_N$.

\iind By theorem~1.10(i) choose a point $d\from P$ such that $d \apart a$.

\iind By part~(viii) choose a point $c$ such that $\B(a,c,d)$ and $\forall b\
(\B(a,b,c) \imp b \in \int_P U)$.

\iind By theorem~2.8(iii) choose a point $b$ such that $\B(a,b,c)$ and $b \out
m_1,\ldots m_N$.

\iind Then $b \in \int_P U$,

\iind and by part~(vii) $b \in \int_P V \OR b \in \ext_P V$.

\iind Thus $\exists b\from\int_P U\ (b \in \int_P V \OR b \in \ext_P V)$.

\ind This shows that $\forall U,V:\poly(P)\ \forall a\from\int_P U\ \exists
b\from\int_P U\ (b \in \int_P V \OR b \in \ext_P V)$.

\medbreak

\ind (i)

\ind The condition $\forall U:\poly(P)\ \NOT U \subsetll U$ follows from
part~(vi).

\ind The condition
$\forall U,V:\poly(P)\ (U \subset V \iff U \subseteq V \and U \subsetll V)$ is
given by the definition.

\ind The conditions 
$\forall U,V:\poly(P)\ (U \apart V \iff U \subsetll V \OR V \subsetll U)$ and
\newline $\forall U,V:\poly(P)\ (U = V \iff U \subseteq V \and V \subseteq U)$
are immediate.

\ind Consider any polygons $U$, $V$, $W\equiv(E_1,\ldots E_r)$ in $P$ such that
$U \subsetll W$.

\iind Choose a point $a$ such that $a \in \ext_P U$ and $a \in \int_P W$.

\iind Choose $k:\set{1,\ldots r}$ such that $a \in \int_P E_k$.

\iind By part~(xi) choose a cell $C$ in $P$ such that $a \in \int_P C$ and
$\forall b\from \int_P C\ b \in \ext_P U$.

\iind Construct a polygon $U^* \equiv (C \cap E_k)$ in $P$ (i.e., a polygon
with a single cell, $C \cap E_k$).

\iind Now $a \in \int_P\, C \cap E_k$, so $a \in \int_P U^*$,

\iind so by part~(xii) choose a point $b \from \int_P U^*$ such that $b \in
\int_P V \OR b \in \ext_P V$.

\iind Then $b \in \int_P\, C \cap E_k$, so $b \in \int_P C$ and $b \in \int_P
E_k$, so $b \in \ext_P U$ and $b \in \int_P W$.

\iind If $b \in \int_P V$ then $U \subsetll V$.

\iind If $b \in \ext_P V$ then $V \subsetll W$.

\iind Thus $U \subsetll V \OR V \subsetll W$.

\ind This shows that $\forall U,V,W:\poly(P)\ (U \subsetll W \imp U \subsetll V
\OR V \subsetll W)$.

\ind Consider any polygons $U,V$ in $P$.

\iind Suppose $U \subseteq V$ and $V \subsetll U$.

\iiind Since $V \subsetll U$ choose a point $a$ such that $a \in \ext_P V$ and
$a \in \int_P U$.

\iiind By part~(iii) $a \in P$.

\iiind By part~(xi) choose a cell $C$ in $P$ such that $a \in \int_P C$ and
$\forall b\from\int_P C\ b \in \ext_P V$.

\iiind Since $U \subseteq V$ choose a point $b \from \int_P C$ such that $b
\in \int_P V$.

\iiind But on the other hand $b \in \ext_P V$.

\iiind This contradicts part~(vi).

\iind This shows that $U \subseteq V \imp \NOT\, V \subsetll U$.

\iind Suppose $\NOT\, V \subsetll U$.

\iiind Consider any point $a\from\int_P U$ and any cell $C$ in $P$ such that
$a \in \int_P C$.

\iiiind We have $U \equiv (C_1,\ldots C_m)$, for some cells $C_1,\ldots C_m$
in $P$.

\iiiind Choose $i:\set{1,\ldots m}$ such that $a \in \int_P C_i$.

\iiiind Construct a polygon $U^* \equiv (C \cap C_i)$ in $P$ (i.e., a polygon
with a single cell, $C \cap C_i$).

\iiiind Now $a \in \int_P\, C \cap C_i$, so $a \in \int_P U^*$,

\iiiind so by part~(xii) choose a point $b\from\int_P U^*$ such that $b \in
\int_P V \OR b \in \ext_P V$.

\iiiind Then $b \in \int_P\, C \cap C_i$, so $b \in \int_P C$ and
$b \in \int_P C_i$, so $b \in \int_P U$.

\iiiind If $b \in \ext_P V$ then $V \subsetll U$, contrary to hypothesis.

\iiiind So $b \in \int_P V$.

\iiiind Thus $\exists b\from\int_P C\ b \in \int_P V$.

\iiind This shows that $\forall a\from\int_P U\ \forall C:\cell(P)\ (a \in
\int_P C \imp \exists b\from\int_P C\ b \in \int_P V)$,

\iiind i.e., $U \subseteq V$.

\iind This shows that $\NOT\, V \subsetll U \imp U \subseteq V$.

\ind This shows that
$\forall U,V:\poly(P)\ (U \subseteq V \iff \NOT\, V \subsetll U)$.

\ind Thus $(\poly(P),=,\apart,\subsetll,\subseteq,\subset)$ is a partially
ordered set.

\medbreak

\ind (xiii)

\ind $\forall C,D:\cell(P)\ (C \subsetll D \iff (C) \subsetll (D))$ is
immediate.

\ind $\forall C,D:\cell(P)\ (C \subseteq D \iff (C) \subseteq (D))$ follows by
contraposition.

\smallskip

This proves the theorem. \qed }

\defn A polygon $U$ in $P$ is \i{inhabited}, $\inhab(U)$, iff $\exists a\ a
\in \int_P U$. If not then it is \i{uninhabited}, $\uninhab(U)$.

$U$ is \i{outhabited}, $\outhab(U)$, iff $\exists a\ a \in \ext_P U$.

\theorem 2.86. For any plane $P$,

\item{(i)} $\forall C:\cell(P)\ (\inhab((C)) \iff \inhab(C))$

\item{(ii)} $\forall U,V:\poly(P)\ (U \subsetll V \imp \outhab(U) \and
\inhab(V))$

\item{(iii)} $\forall U,V:\poly(P)\ (\inhab(V) \imp \inhab(U) \OR U \subsetll
V)$

\item{(iv)} $\forall U,V:\poly(P)\ (\uninhab(V) \imp V \subseteq U)$

\item{(v)} $\forall U,V:\poly(P)\ (V \subseteq U \and \uninhab(U) \imp
\uninhab(V))$

\item{(vi)} $\exists U:\poly(P)\ \uninhab(U)$

\item{(vii)} $\forall U,V:\poly(P)\ (\outhab(U) \imp U \subsetll V \OR
\outhab(V))$

\indentedlayout{

\proof

Consider any plane $P$.

\ind (i) and (ii) are immediate.

\ind (iii)

\ind Consider any polygons $U,V$ in $P$ such that $V$ is inhabited.

\iind Choose a point $a \from \int_P V$.

\iind By theorem~2.85(xii) choose a point $b \from \int_P V$ such that ${b \in
\int_P U} \OR {b \in \ext_P U}$.

\iind Then $\inhab(U) \OR U \subsetll V$.

\ind This shows that $\forall U,V:\poly(P)\ (\inhab(V) \imp \inhab(U) \OR U
\subsetll V)$.

\medbreak

\ind (iv) and (v) follow by contraposition from (ii) and (iii).

\medbreak

\ind (vi)

\ind Choose a halfplane $X$ in $P$.

\ind By theorem~2.75(vii) the cell $(X,\compl X)$ is uninhabited;

\ind then by part~(i) so is the polygon $((X,\compl X))$.

\ind Thus $\exists U:\poly(P)\ \uninhab(U)$.

\medbreak

\ind (vii)

\ind Consider any polygons $U,V$ in $P$ such that $U$ is outhabited.

\iind Choose a point $a \from \ext_P U$.

\iind By theorem~2.85(xi) choose a cell $C$ in $P$ such that $a \in \int_P C$
and $\forall b\from\int_P C\ b \in \ext_P U$.

\iind Now $a \in \int_P\, (C)$, so by theorem~2.85(xii) choose a point
$b \from \int_P\, (C)$ such that $b \in \int_P V \OR b \in \ext_P V$.

\iind Then $b \in \int_P C$, so $b \in \ext_P U$.

\iind If $b \in \int_P V$ then $U \subsetll V$.

\iind If $b \in \ext_P V$ then $\outhab(V)$.

\iind Thus $U \subsetll V \OR \outhab(V)$.

\ind This shows that
$\forall U,V:\poly(P)\ (\outhab(U) \imp U \subsetll V \OR \outhab(V))$.

\smallbreak

This proves the theorem. \qed }

\defn Given polygons $U\equiv(C_1,\ldots C_m)$ and $V\equiv(D_1,\ldots D_n)$
in a plane $P$, the \i{union} $U \cup V$ is a polygon in $P$ defined by
$$ U \cup V \equiv (C_1,\ldots C_m,D_1,\ldots D_n). $$
Note that $\conlines(U \cup V) = \conlines(U) \cup \conlines(V)$.

\theorem 2.87. For any plane $P$,

\item{(i)} $\forall U,V:\poly(P)\ \forall a\ (a \in \int_P\, U \cup V
\iff a \in \int_P U \OR a \in \int_P V)$

\item{(ii)} $\forall U,V:\poly(P)\ \forall a\ (a \in \ext_P\, U \cup V
\iff a \in \ext_P U \and a \in \ext_P V)$

\item{(iii)} $\forall U,V:\poly(P)\ (U, V \subseteq U \cup V)$

\item{(iv)} $\forall U,V,W:\poly(P)\ (U \cup V \subseteq W \iff U,V \subseteq
W)$

\item{(v)} $\forall U,U',V,V':\poly(P)\ (U \subseteq U' \and V \subseteq V'
\imp U \cup V \subseteq U' \cup V')$

\item{(vi)} $\forall U,U',V,V':\poly(P)\ (U = U' \and V = V'
\imp U \cup V = U' \cup V')$

\item{(vii)} $\forall U,W:\poly(P)\ (U \subset W \imp \exists V:\poly(P)\
U \subset V \subset W)$.

\indentedlayout{

\proof

Consider any plane $P$.

\ind (i,ii) are immediate.

\ind (iii)

\ind Consider any polygons $U,V$ in $P$.

\iind By part~(i) $\forall a\ (a \in \int_P U \imp a \in \int_P\, U \cup
V)$,

\iind so by theorem~2.85(vii) $U \subseteq U \cup V$.

\iind Similarly $V \subseteq U \cup V$.

\ind This shows that $\forall U,V:\poly(P)\ (U, V \subseteq U \cup V)$.

\medbreak

\ind (iv)

\ind Consider any polygons $U,V,W$ in $P$.

\iind If $U \cup V \subseteq W$ then by part~(i) $U,V \subseteq U \cup V
\subseteq W$.

\iind Suppose $U,V \subseteq W$.

\iiind Consider any point $a\from \int_P\, U \cup V$ and any cell $C$ in $P$
such that $a \in \int_P C$.

\iiiind By part~(i) $a \in \int_P U \OR a \in \int_P V$,

\iiiind and in either case $\exists b\from\int_P C\ b \in \int_P W$.

\iiind This shows that $\forall a\from\int_P\, U \cup V\ \forall C:\cell(P)\
(a \in \int_P C \imp {\exists b\from\int_P C\ b \in \int_P W})$,

\iiind i.e, $U \cup V \subseteq W$.

\iind This shows that $U,V \subseteq W \imp U \cup V \subseteq W$.

\ind This shows that $\forall U,V,W:\poly(P)\ (U \cup V \subseteq W \iff U,V
\subseteq W)$.

\medbreak

\ind (v)

\ind Consider any polygons $U,U',V,V'$ in $P$ such that $U \subseteq U'$ and
$V \subseteq V'$.

\iind By part~(iii) $U \subseteq U' \subseteq U' \cup V'$ and
$V \subseteq V' \subseteq U' \cup V'$,

\iind so by part~(iv) $U \cup V \subseteq U' \cup V'$.

\ind This shows that $\forall U,U',V,V':\poly(P)\ (U \subseteq U' \and V
\subseteq V' \imp U \cup V \subseteq U' \cup V')$.

\medbreak

\ind (vi) follows immediately from part~(v).

\medbreak

\ind (vii)

\ind Consider any polygons $U$ and $W\equiv(E_1,\ldots E_p)$ in $P$ such that $U
\subset W$.

\iind Then $U \subseteq W$,

\iind and $U \subsetll W$, so choose a point $a$ such that $a \in \ext_P U$
and $a \in \int_P W$.

\iind Choose $k:\set{1,\ldots p}$ such that $a \in \int_P E_k$.

\iind By theorem~2.85(xi) choose a cell $C$ in $P$ such that $a \in \int_P C$
and $\forall b\from\int_P C\ b \in \ext_P U$.

\iind Then $a \in \int_P\, E_k \cap C$.

\iind By theorem~2.7(iv) choose a point $c\from P$ such that $a \apart c$.

\iind By theorem~2.72(x) choose a point $b$ such that $\B(a,b,c)$ and $b \in
\int_P\, E_k \cap C$.

\iind Then $b \in \int_P E_k$ and $b \in \int_P C$, so $b \in \int_P W$ and
$b \in \ext_P U$.

\iind By theorem~2.70(xiii) choose a halfplane $X$ such that $a \in \int_P X$
and $b \in \ext_P X$.

\iind Choose the polygon $V \equiv U \cup (E_k \cap C \cap (X))$ in $P$.

\iind Then $a \in \int_P\, (X)$, so $a \in \int_P\, E_k \cap C \cap (X)$,
so $a \in \int_P\,(E_k \cap C \cap (X))$,

\iind so $a \in \int_P V$, so $U \subsetll V$.

\iind By part~(iii) $U \subseteq V$.

\iind Hence $U \subset V$.

\iind Now $b \in \ext_P\,(X)$, so $b \in \ext_P\, E_k \cap C \cap (X)$,

\iind so by part~(ii) $b \in \ext_P V$,

\iind so $V \subsetll W$.

\iind Consider any point $d\from\int_P\, E_k \cap C \cap (X)$.

\iiind By theorem~2.73(i) $d \in \int_P E_k$,

\iiind so $d \in \int_P W$.

\iind This shows that $\forall d\ (d \in \int_P\, E_k \cap C \cap (X)
\imp d \in \int_P W)$.

\iind Hence by theorem~2.85(vii) $E_k \cap C \cap (X) \subseteq W$.

\iind Since $U \subseteq W$ also, part~(iv) gives $V \subseteq W$.

\iind Hence $V \subset W$.

\iind Thus $\exists V:\poly(P)\ U \subset V \subset W$.

\ind This shows that $\forall U,W:\poly(P)\ (U \subset W \imp \exists
V:\poly(P)\ U \subset V \subset W)$.

This proves the theorem. \qed }

\defn Two polygons $U,V$ in $P$ are \i{disjoint}, $\disj(U,V)$, iff $\NOT
\exists a\ (a \in \int_P U \and a \in \int_P V)$.

A polygon $U\equiv (C_1,\ldots C_m)$ is \i{discrete}, $\disc(U)$, iff
$\bigwedge_{i,j=1}^m (i \ne j \imp \disj(C_i,C_j))$.

\theorem 2.88. For any plane $P$,

\item{(i)} $\forall U,V,U':\poly(P)\ ( \exists a\ (a \in \int_P U'
\and a \in \int_P V) \imp \exists a\ ({a \in \int_P U} \and{ a
\in \int_P V}) \allowbreak \OR {U \subsetll U'})$

\item{(ii)} $\forall U,V,U',V':\poly(P)\ (U' \subseteq U \and V'
\subseteq V \and \disj(U,V) \imp \disj(U',V'))$

\item{(iii)} $\forall(C_1,\ldots C_m),(D_1,\ldots D_n):\poly(P)\
(\disj((C_1,\ldots C_m),(D_1,\ldots D_n)) \iff \newline \bigwedge_{i=1}^m
\bigwedge_{j=1}^n \disj(C_i,D_j))$

\item{(iv)} $\forall U,V,W\ (\disj(U \cup V,W) \iff \disj(U,W) \and \disj(V,W))$

\item{(v)} $\forall U_1,\ldots U_m:\poly(P)\
(\disc\bigl(\bigcup_{i=1}^m U_i\bigr) \iff \bigwedge_{i=1}^m \disc(U_i) \and
\bigwedge_{i,j=1}^m (i \ne j \imp \disj(U_i,U_j)))$\!\!

\item{(vi)} $\forall U,V:\poly(P)\ (\uninhab(U) \imp \disj(U,V) \and U \cup V =
V)$

\item{(vii)} $\forall U,V:\poly(P)\ (\disj(U,V) \and \inhab(V) \imp U \subset
U \cup V)$

\item{(viii)} $\forall U,U',V,V':\poly(P)\ (\disj(U',V) \and U \subset
U' \and V \subseteq V' \imp U \cup V \subset U' \cup V')$

\indentedlayout{

\proof

Consider any plane $P$.

\ind (i)

\ind Consider any polygons $U$, $V\equiv(D_1,\ldots D_n)$ and
$U'\equiv(C'_1,\ldots C'_m)$ in $P$ such that $\exists a\ (a \in \int_P U' \and
a \in \int_P V)$.

\iind Choose such a point $a$.

\iind Choose $i:\set{1,\ldots m}$ such that $a \in \int_P C'_i$,
and $j:\set{1,\ldots n}$ such that $a \in \int_P D_j$.

\iind Construct a polygon $W \equiv (C'_i \cap D_j)$, giving $a \in \int_P W$.

\iind By theorem~2.85(xi) choose a point $b \from \int_P W$ such that $b \in
\int_P U \OR b \in \ext_P U$.

\iind Then $b \in \int_P\, C'_i \cap D_j$, so $b \in \int_P C'_i$
and $b \in \int_P D_j$, so $b \in \int_P U'$ and $b \in \int_P V$.

\iind If $b \in \int_P U$ then (taking the bound variable $a \equiv b$) $\exists
a\ (a \in \int_P U \and a \in \int_P V)$.

\iind If $b \in \ext_P U$ then $\exists b\ (b \in \ext_P U \and b \in \int_P
U')$, so $U \subsetll U'$.

\iind Thus we have $\exists a\ (a \in \int_P U \and a \in \int_P
V) \OR U \subsetll U'$.

\ind This shows that $\forall U,V,U':\poly(P)\ ( \exists a\ (a \in \int_P U'
\and a \in \int_P V) \imp \exists a\ ({a \in \int_P U} \and{ a
\in \int_P V}) \OR {U \subsetll U'})$.

\medbreak

\ind (ii)

\ind Consider any polygons $U,V,U',V'$ in $P$ such that $U' \subseteq U$ and
$V' \subseteq V$ and $\disj(U,V)$.

\iind By part~(i) $\disj(U',V)$,

\iind so $\disj(V,U')$,

\iind so by part~(i) $\disj(V',U')$,

\iind so $\disj(U',V')$.

\ind This shows that $\forall U,V,U',V':\poly(P)\ (U' \subseteq U \and V'
\subseteq V \and \disj(U,V) \imp \disj(U',V'))$.

\medbreak

\ind (iii) is immediate.

\medbreak

\ind (iv)

\ind Consider any polygons $U,V,W$ in $P$.

\iind Part~(ii) gives $\disj(U \cup V,W) \imp \disj(U,W) \and \disj(V,W)$.

\iind Suppose $\disj(U,W)$ and $\disj(V,W)$.

\iiind Consider any point $a$ such that $a \in \int_P\, U \cup V$ and $a \in
\int_P W$.

\iiiind Then $a \in \int_P U \OR a \in \int_P V$,

\iiiind but either disjunct contradicts $a \in \int_P W$.

\iiind This shows that $\NOT\exists a\ (a \in \int_P\, U \cup V \and a \in
\int_P W)$,

\iiind i.e., $\disj(U \cup V,W)$.

\iind This shows that $\disj(U,W) \and \disj(V,W) \imp \disj(U \cup V,W)$.

\ind This shows that
$\forall U,V,W\ (\disj(U \cup V,W) \iff \disj(U,W) \and \disj(V,W))$.

\medbreak

\ind (v)

\ind Consider any polygons $U_1,\ldots U_m$ in $P$.

\iind Then $\bigcup_{i=1}^m U_i \equiv (C_1,\ldots C_n)$, where $C_1,\ldots
C_n$ are the cells of $U_1,\ldots U_m$.

\iind Suppose $\bigwedge_{i=1}^m \disc(U_i)$ and $\bigwedge_{i,j=1}^m (i \ne j
\imp \disj(U_i,U_j))$.

\iiind Consider any unequal $k,l:\set{1,\ldots n}$.

\iiiind Then $C_k$ is a cell of $U_i$ and $C_l$ a cell of $U_j$, for some
$i,j:\set{1,\ldots m}$.

\iiiind If $i = j$ then, since $\disc(U_i)$, we have $\disj(C_k,C_l)$.

\iiiind If $i \ne j$ then $\disj(U_i,U_j)$ so by part~(iii) $\disj(C_k,C_l)$.

\iiiind Thus in both cases $\disj(C_k,C_l)$.

\iiind This shows that $\bigwedge_{k,l=1}^n (k \ne l \imp \disj(C_k,C_l))$,

\iiind i.e., $\disc\bigl(\bigcup_{i=1}^m U_i\bigr)$.

\iind This shows that $\bigwedge_{i=1}^m \disc(U_i) \and \bigwedge_{i,j=1}^m (i
\ne j \imp \disj(U_i,U_j)) \imp \disc\bigl(\bigcup_{i=1}^m U_i\bigr)$.

\iind Conversely suppose $\disc\bigl(\bigcup_{i=1}^m U_i\bigr)$.

\iiind Consider any $i:\set{1,\ldots m}$.

\iiiind Any two cells $C_k,C_l$ in $U_i$ are also in $\bigcup_{i=1}^m U_i$, so
$\disj(C_k,C_l)$.

\iiiind Thus $\disc(U_i)$.

\iiind This shows that $\bigwedge_{i=1}^m \disc(U_i)$.

\iiind For any unequal $i,j:\set{1,\ldots m}$, part~(iii) gives
$\disj(U_i,U_j)$.

\iind This shows that $\disc\bigl(\bigcup_{i=1}^m U_i\bigr) \imp
\bigwedge_{i=1}^m \disc(U_i) \and \bigwedge_{i,j=1}^m (i \ne j \imp
\disj(U_i,U_j))$.

\ind This shows that $\forall U_1,\ldots U_m:\poly(P)\
(\disc\bigl(\bigcup_{i=1}^m U_i\bigr) \iff \bigwedge_{i=1}^m \disc(U_i) \and
\bigwedge_{i,j=1}^m (i \ne j \imp \disj(U_i,U_j)))$.

\medbreak

\ind (vi)

\ind Consider any polygons $U,V$ in $P$, where $U$ is uninhabited.

\iind Then $\disj(U,V)$ follows immediately.

\iind By theorem~2.86(iv) $U \subseteq V$,

\iind so by theorem~2.87(iv) $U \cup V = V$.

\ind This shows that $\forall U,V:\poly(P)\ (\uninhab(U) \imp \disj(U,V) \and
U \cup V = V)$.

\medbreak

\ind (vii)

\ind Consider any disjoint polygons $U,V$ in $P$ such that $V$ is inhabited.

\iind By theorem~2.87(iii) $U \subseteq U \cup V$.

\iind Choose a point $a \from \int_P V$.

\iind Then $a \in \int_P U \cup V$ too,

\iind so $\exists a\ (a \in \int_P U \cup V \and a \in \int_P V)$,

\iind but since $\disj(U,V)$ we cannot have $\exists a\ (a \in \int_P U \and a
\in \int_P V)$.

\iind Hence by part~(i) $U \subsetll U \cup V$.

\iind Thus $U \subset U \cup V$.

\ind This shows that $\forall U,V:\poly(P)\ (\disj(U,V) \and \inhab(V) \imp U
\subset U \cup V)$.

\medbreak

\ind (viii)

\ind Consider any polygons $U,U',V,V'$ in $P$ such that $\disj(U',V)$ and
$U \subset U'$ and $V \subseteq V'$.

\iind By theorem~2.87(v) $U \cup V \subseteq U' \cup V'$.

\iind Choose a point $a$ such that $a \in \ext_P U$ and $a \in \int_P U'$.

\iind By theorem~2.85(xi) choose a cell $C$ in $P$ such that $a \in \int_P C$
and $\forall b\from\int_P C\ b \in \ext_P U$.

\iind Then $a \in \int_P U' \cap (C)$,

\iind so by theorem~2.85(xii) choose a point $b \from \int_P U' \cap (C)$ such
that $b \in \int_P V \OR b \in \ext_P V$.

\iind Thus $b \in \int_P U'$;

\iind so since $\disj(U',V)$ we cannot have $b \in \int_P V$,

\iind so in fact $b \in \ext_P V$.

\iind Also $b \in \int_P C$, so $b \in \ext_P U$.

\iind Thus $b \in \ext_P U \cup V$.

\iind But also $b \in \int_P U' \cup V'$.

\iind Thus $U \cup V \subsetll U' \cup V'$,

\iind so $U \cup V \subset U' \cup V'$.

\ind This shows that $\forall U,U',V,V':\poly(P)\ (\disj(U',V) \and U \subset
U' \and V \subseteq V' \imp U \cup V \subset U' \cup V')$.

This proves the theorem. \qed }

\defn Given polygons $U \equiv (C_1,\ldots C_m)$ and $V \equiv (D_1,\ldots
D_n)$ in a plane $P$, the \i{intersection} $U \cap V$ is a polygon in $P$
defined by
$$ U \cap V \equiv (C_1 \cap D_1, C_1 \cap D_2, \ldots C_1 \cap D_n,
C_2 \cap D_1, \ldots C_m \cap D_n). $$
Note that $\conlines(U \cap V) = \conlines(U) \cup \conlines(V)$.

\theorem 2.89. For any plane $P$,

\item{(i)} $\forall U,V:\poly(P)\ \forall a\ (a \in \int_P\, U \cap V \iff a
\in \int_P U \and a \in \int_P V)$

\item{(ii)} $\forall U,V:\poly(P)\ \forall a\ (a \in \ext_P\, U \cap V \iff a
\in \ext_P U \OR a \in \ext_P V)$

\item{(iii)} $\forall U,V:\poly(P)\ U \cap V \subseteq U,V$

\item{(iv)} $\forall U,V,W:\poly(P)\ (W \subseteq U \cap V \iff W \subseteq
U,V)$

\item{(v)} $\forall U,U',V,V':\poly(P)\ (U \subseteq U' \and V \subseteq V'
\imp U \cap V \subseteq U' \cap V')$

\item{(vi)} $\forall U,U',V,V':\poly(P)\ (U = U' \and V = V' \imp U \cap V = U'
\cap V')$

\item{(vii)} $\forall U,V:\poly(P)\ (\disc(U) \and \disc(V) \imp \disc(U \cap
V))$.

\indentedlayout{

\proof

Consider any plane $P$.

\ind (i)

\ind Consider any polygons $U\equiv(C_1,\ldots C_m)$ and $V\equiv(D_1,\ldots
D_n)$ in $P$ and any point $a$.

\iind Then (with $i$ ranging over $\set{1,\ldots m}$ and $j$ ranging over
$\set{1,\ldots n}$)
$$\eqalign{
&a \in \int_P\, (U \cap V) \cr
&\iff \exists i\ \exists j\ a \in \int_P\, (C_i \cap D_j)
\iff \exists i\ \exists j\ (a \in \int_P C_i \and a \in \int_P D_j)
\cr&
\iff \exists i\ (a \in \int_P C_i \and \exists j\ a \in \int_P D_j)
\iff \exists i\ a \in \int_P C_i \and \exists j\ a \in \int_P D_j
\cr&
\iff a \in \int_P U \and a \in \int_P V.
}$$

\ind This shows that $\forall U,V:\poly(P)\ \forall a\ (a \in \int_P\, (U \cap
V) \iff a \in \int_P U \and a \in \int_P V)$.

\medbreak

\ind (ii)

\ind Consider any polygons $U\equiv(C_1,\ldots C_m)$ and $V\equiv(D_1,\ldots
D_n)$ in $P$ and any point $a$.

\iind Then (with $i$ ranging over $\set{1,\ldots m}$ and $j$ ranging over
$\set{1,\ldots n}$)
$$\eqalign{
&a \in \ext_P\, (U \cap V) \cr
&\iff \forall i\ \forall j\ a \in \ext_P\, (C_i \cap D_j)
\iff \forall i\ \forall j\ (a \in \ext_P C_i \OR a \in \ext_P D_j)
\cr&
\iff \forall i\ (a \in \ext_P C_i \OR \forall j\ a \in \ext_P D_j)
\iff \forall i\ a \in \ext_P C_i \OR \forall j\ a \in \ext_P D_j
\cr&
\iff a \in \ext_P U \OR a \in \ext_P V.
}$$

\ind This shows that $\forall U,V:\poly(P)\ \forall a\ (a \in \ext_P\, (U \cap
V) \iff a \in \ext_P U \OR a \in \ext_P V)$.

\medbreak

\ind (iii)

\ind Consider any polygons $U,V$ in $P$.

\iind By part~(i) $\forall a\ (a \in \int_P\, (U \cap V) \imp a \in U)$ and
$\forall a\ (a \in \int_P\, (U \cap V) \imp a \in V)$,

\iind so by theorem~2.85(vii) $U \cap V \subseteq U$ and $U \cap V \subseteq
V$.

\ind This shows that $\forall U,V:\poly(P)\ U \cap V \subseteq U,V$.

\medbreak

\ind (iv)

\ind Consider any polygons $U \equiv (C_1,\ldots C_m)$,
$V \equiv (D_1,\ldots D_n)$ and $W \equiv (E_1,\ldots E_r)$ in $P$.

\iind Suppose $W \subseteq U \cap V$.

\iiind Then by part~(i) $W \subseteq U \cap V \subseteq U,V$.

\iind This shows that $W \subseteq U \cap V \imp W \subseteq U,V$.

\iind Conversely suppose $W \subseteq U,V$.

\iiind Consider any point $a \from \int_P W$ and any cell $C$ in $P$ such that
$a \in \int_P C$.

\iiiind Choose $k:\set{1,\ldots r}$ such that $a \in \int_P E_k$.

\iiiind Then $a \in \int_P\, C \cap E_k$,

\iiiind so since $W \subseteq U$ choose a point $b \from \int_P\, C \cap E_k$
such that $b \in \int_P U$.

\iiiind Then $b \in \int_P E_k$, so $b \in \int_P W$.

\iiiind Choose $i:\set{1,\ldots m}$ such that $b \in \int_P C_i$.

\iiiind Then $b \in \int_P\, C \cap E_k \cap C_i$,

\iiiind so since $W \subseteq V$ choose a point
$c \from \int_P\, C \cap E_k \cap C_i$ such that $c \in \int_P V$.

\iiiind Choose $j:\set{1,\ldots n}$ such that $c \in \int_P D_j$.

\iiiind Then $c \in \int_P C$ and $c \in \int_P\, C_i \cap D_j$, so $c \in
\int_P\, U \cap V$.

\iiiind Thus $\exists c \from \int_P C\ c \in \int_P\, U \cap V$.

\iiind This shows that $\forall a \from \int_P W\ \forall C:\cell(P)\ (a \in
\int_P C \imp \exists c \from \int_P C\ c \in \int_P\, U \cap V)$,

\iiind i.e., $W \subseteq U \cap V$.

\iind This shows that $W \subseteq U,V \imp W \subseteq U \cap V$.

\ind This shows that $\forall U,V,W:\poly(P)\ (W \subseteq U \cap V \iff W
\subseteq U,V)$.

\medbreak

\ind (v)

\ind Consider any polygons $U,U',V,V'$ in $P$ such that $U \subseteq U'$ and
$V \subseteq V'$.

\iind By part~(iii) $U \cap V \subseteq U \subseteq U'$ and $U \cap V
\subseteq V \subseteq V'$,

\iind so by part~(iv) $U \cap V \subseteq U' \cap V'$.

\ind This shows that $\forall U,U',V,V':\poly(P)\ (U \subseteq U' \and V
\subseteq V' \imp U \cap V \subseteq U' \cap V')$

\medbreak

\ind (vi) follows immediately from part~(v).

\medbreak

\ind (vii)

\ind Consider any discrete polygons $U \equiv (C_1,\ldots C_m)$ and $V \equiv
(D_1,\ldots D_n)$ in $P$.

\iind Consider any $(i,j),(k,l) \in \set{1,\ldots m} \times \set{1,\ldots n}$
such that $(i,j) \ne (k,l)$.

\iiind Consider any point $a$ such that $a \in \int_P\, (C_i \cap D_j)$ and $a
\in \int_P\, (C_k \cap D_l)$.

\iiiind Then $a \in \int_P C_i$ and $a \in \int_P D_j$ and
$a \in \int_P C_k$ and $a \in \int_P D_l$.

\iiiind Since $U$ is discrete this is possible only if $i = k$.

\iiiind Since $V$ is discrete we have similarly $j = l$.

\iiiind Thus $(i,j) = (k,l)$

\iiiind contrary to hypothesis.

\iiind This shows that $\NOT\exists a\ (a \in \int_P\, (C_i \cap D_j) \and a \in
\int_P\, (C_k \cap D_l))$,

\iiind i.e., $\disj(C_i \cap D_j, C_k \cap D_l)$.

\iind This shows that $\forall(i,j),(k,l) \from
\set{1,\ldots m} \times \set{1,\ldots n}\ ((i,j) \ne (k,l) \imp \disj(C_i \cap
D_j, C_k \cap D_l))$,

\iind i.e., $\disc(U \cap V)$.

\ind This shows that $\forall U,V:\poly(P)\ (\disc(U) \and \disc(V) \imp
\disc(U \cap V))$.

This proves the theorem. \qed }

\defn Given polygons $U \equiv (C_1,\ldots C_m)$ and $V \equiv (D_1,\ldots
D_n)$ in a plane $P$, $U$ is a \i{refinement} of $V$, written $U \finer V$ or $V
\coarser U$, iff $\forall i:\set{1,\ldots m}\ \exists j:\set{1,\ldots n}\ C_i
\subseteq D_j$.

\theorem 2.90. For any plane $P$,

\item{(i)} $\forall U:\poly(P)\ U \finer U$

\item{(ii)} $\forall U,V:\poly(P)\ (U \finer V \imp U \subseteq V)$

\item{(iii)} $\forall U,V,W:\poly(P)\ (U \finer V \and V \finer W \imp U \finer
W)$

\item{(iv)} $\forall U,V:\poly(P)\ U,V \finer U \cup V$

\item{(v)} $\forall U,V,W:\poly(P)\ (U \cup V \finer W \iff U,V \finer W)$

\item{(vi)} $\forall U,V:\poly(P)\ U \cap V \finer U,V$

\item{(vii)} $\forall U,V,W:\poly(P)\ (U \finer V \cap W \iff U \finer V,W)$

\indentedlayout{

\proof

Consider any plane $P$.

\ind (i) is immediate.

\medbreak

\ind (ii)

\ind Consider any polygons $U\equiv(C_1,\ldots C_m)$ and $V\equiv(D_1,\ldots
D_n)$ in $P$ such that $U \finer V$.

\iind Consider any point $a \from \int_P U$.

\iiind Choose $i:\set{1,\ldots m}$ such that $a \in \int_P C_i$.

\iiind Since $U \finer V$ choose $j:\set{1,\ldots n}$ such that $C_i \subseteq
D_j$.

\iiind Then $a \in \int_P D_j$, so $a \in \int_P V$.

\iind This shows that $\forall a\ (a \in \int_P U \imp a \in \int_P V)$,

\iind so by theorem~2.85(vii) $U \subseteq V$.

\ind This shows that $\forall U,V:\poly(P)\ (U \finer V \imp U \subseteq V)$.

\medbreak

\ind (iii)

\ind Consider any polygons $U\equiv(C_1,\ldots C_m)$ and $V\equiv(D_1,\ldots
D_n)$ and $W \equiv (E_1,\ldots E_r)$ in $P$ such that $U \finer V$ and $V
\finer W$.

\iind Consider any $i:\set{1,\ldots m}$.

\iiind Choose $j:\set{1,\ldots n}$ such that $C_i \subseteq D_j$.

\iiind Choose $k:\set{1,\ldots r}$ such that $D_j \subseteq E_k$.

\iiind Then $C_i \subseteq E_k$.

\iiind Thus $\exists k:\set{1,\ldots r}\ C_i \subseteq E_k$,

\iind This shows that $\forall i:\set{1,\ldots m}\ \exists k:\set{1,\ldots r}\
C_i \subseteq E_k$,

\iind i.e., $U \finer W$.

\ind This shows that $\forall U,V,W:\poly(P)\ (U \finer V \and V \finer W \imp
U \finer W)$.

\medbreak

\ind (iv,v) are immediate.

\medbreak

\ind (vi)

\ind Consider any polygons $U \equiv (C_1,\ldots C_m)$ and
$V \equiv (D_1,\ldots D_n)$ in $P$.

\iind For each $i:\set{1,\ldots m}$ and $j:\set{1,\ldots n}$,
$C_i \cap D_j \subseteq C_i,D_j$,

\iind Thus $U \cap V \finer U,V$.

\ind This shows that $\forall U,V:\poly(P)\ U \cap V \finer U,V$.

\medbreak

\ind (vii)

\ind Consider any polygons $U\equiv(C_1,\ldots C_m)$ and $V\equiv(D_1,\ldots
D_n)$ and $W \equiv (E_1,\ldots E_r)$ in $P$.

\iind Then
$$\eqqalign{}{
U \finer V \cap W
&\iff \forall i\ \exists j,k\ C_i \subseteq D_j \cap E_k &\cr
&\iff \forall i\ \exists j,k\ C_i \subseteq D_j,E_k
&\text{by theorem~2.89(iv)}\cr
&\iff \forall i\ (\exists j\ C_i \subseteq D_j \and \exists k\ C_i \subseteq
E_k)
&\cr
&\iff \forall i\ \exists j\ C_i \subseteq D_j \and
\forall i\ \exists k\ C_i \subseteq E_k &\cr
&\iff U \finer V,W &\cr
}$$

\iind where $i$ ranges over $\set{1,\ldots m}$, $j$ ranges over
$\set{1,\ldots n}$, and $k$ ranges over $\set{1,\ldots r}$.

\ind This shows that $\forall U,V,W:\poly(P)\ (U \finer V \cap W \iff U \finer
V, W)$.

This proves the theorem. \qed }

\defn Given a cell $C\equiv(X_1,\ldots X_m)$ in a plane $P$, the \i{complement}
$\compl C$ and the \i{discrete complement} $\dcompl C$ are polygons in $P$
defined by
$$\eqalign{
\compl C &\equiv ((\compl{X_1}),\ldots (\compl{X_m})) \cr
\dcompl C &\equiv ((\compl{X_1}), (X_1,\compl{X_2}),
(X_1,X_2,\compl{X_3}), \ldots (X_1,\ldots X_{m-1},\compl{X_m})).
}$$
Note that $\conlines(\compl C), \conlines(\dcompl C) = \conlines(C)$.

Given a polygon $U\equiv(C_1,\ldots C_m)$ in $P$, the \i{complement} $\compl U$
and the \i{discrete complement} $\dcompl U$ are polygons in $P$ defined by
$$\eqalign{
\compl U &\equiv \compl{C_1} \cap \cdots \cap \compl{C_m} \cr
\dcompl U &\equiv \dcompl{C_1} \cap \cdots \cap \dcompl{C_m}.
}$$
Note that $\conlines(\compl U), \conlines(\dcompl U) = \conlines(U)$.

\theorem 2.91. For any plane $P$,

\item{(i)} $\forall C:\cell(P)\ \forall a\from P\ (a \in \int_P
\compl C \iff a \in \ext_P C)$

\item{(ii)} $\forall C:\cell(P)\ \forall a\from P\ (a \in \ext_P \compl C
\iff a \in \int_P C)$

\item{(iii)} $\forall U:\poly(P)\ \forall a\from P\ (a \in \int_P \compl U \iff
a \in \ext_P U)$

\item{(iv)} $\forall U:\poly(P)\ \forall a\from P\ (a \in
\ext_P \compl U \iff a \in \int_P U)$

\item{(v)} $\forall C:\cell(P)\ \compl C = \dcompl C$

\item{(vi)} $\forall C:\cell(P)\ \disc(\dcompl C)$

\item{(vii)} $\forall U:\poly(P)\ \compl U = \dcompl U$

\item{(viii)} $\forall U:\poly(P)\ \disc(\dcompl U)$

\item{(ix)} $\forall U,V:\poly(P)\ U \cup (V \cap \compl U) = U \cup V$

\item{(x)} $\forall U:\poly(P)\ (\disj(U, \compl U) \and \disj(U,\dcompl U))$

\indentedlayout{

\proof

Consider any plane $P$.

\ind (i)

\ind For any cell $C\equiv(X_1,\ldots X_m)$ in $P$ and any point $a\from P$,
$$\eqqalign{\hskip-35pt}{
a \in \int_P \compl C
&\iff \tbigvee_{i=1}^m a \in \int_P\, (\compl{X_i})
\iff \tbigvee_{i=1}^m a \in \int_P \compl{X_i}
&\cr
&\iff \tbigvee_{i=1}^m a \in \ext_P X_i
&\text{by theorem~2.71(ii)}\cr
&\iff a \in \ext_P C.
&\cr
}$$

\ind (ii)

\ind For any cell $C\equiv(X_1,\ldots X_m)$ in $P$ and any point $a\from P$,
$$\eqqalign{\hskip-40pt}{
a \in \ext_P \compl C
&\iff \tbigwedge_{i=1}^m a \in \ext_P\, (\compl{X_i})
\iff \tbigwedge_{i=1}^m a \in \ext_P \compl{X_i}
&\cr
&\iff \tbigwedge_{i=1}^m a \in \int_P X_i
&\text{by theorem~2.71(iii)}\cr
&\iff a \in \int_P C.
&\cr
}$$

\ind (iii)

\ind For any polygon $U\equiv(C_1,\ldots C_m)$ in $P$ and any point $a\from P$,
$$\eqqalign\quad{
a \in \int_P \compl U
&\iff \tbigwedge_{i=1}^m a \in \int_P \compl{C_i}
&\text{by theorem~2.73(i)}\cr
&\iff \tbigwedge_{i=1}^m a \in \ext_P C_i
&\text{by part~(i)}\cr
&\iff a \in \ext_P U.
&\cr
}$$

\ind (iv)

\ind For any polygon $U\equiv(C_1,\ldots C_m)$ in $P$ and any point $a\from P$,
$$\eqqalign\quad{
a \in \ext_P \compl U
&\textstyle\iff \tbigvee_{i=1}^m a \in \ext_P \compl{C_i}
&\text{by theorem~2.73(ii)}\cr
&\textstyle\iff \tbigvee_{i=1}^m a \in \int_P C_i
&\text{by part~(ii)}\cr
&\iff a \in \int_P U.
&\cr
}$$

\ind (v)

\ind Consider any cell $C\equiv(X_1,\ldots X_m)$ in $P$.

\iind $C$ has construction lines $l_1,\ldots l_m$.

\iind Consider any point $a\from\int_P \compl C$, and any cell $D$ in $P$ such
that $a \in \int_P D$.

\iiind Choose $k:\set{1,\ldots m}$ such that $a \in \int_P\, (\compl{X_k})$.

\iiind Then $a \in \int_P\, D \cap (\compl{X_k})$,

\iiind so by theorem~2.72(xv) choose a point $b\from\int_P\, D \cap
(\compl{X_k})$ such that $b \out l_1,\ldots l_m$.

\iiind This gives $\bigwedge_{i=1}^m (b \in \int_P X_i \OR b \in
\ext_P X_i)$.

\iiind Also $b \in \int_P D$ and $b \in \int_P\, (\compl{X_k})$,
so $b \in \int_P \compl{X_k}$, so $b \in \ext_P X_k$.

\iiind So choose the least $i:\set{1,\ldots m}$ such that $b \in \ext_P X_i$.

\iiind This gives $\bigwedge_{j=1}^{i-1} b \in \int_P X_j$ and $b \in \int_P
\compl{X_i}$,

\iiind so $b \in \int_P\, (X_1,\ldots X_{i-1},\compl{X_i})$,

\iiind so $b \in \int_P \dcompl C$.

\iiind Thus $\exists b\from\int_P D\ b \in \int_P \dcompl C$.

\iind This shows that $\forall a\from\int_P \compl C\ \forall D:\cell(P)\
(a \in \int_P D \imp {\exists b\from\int_P D}\ {b \in \int_P \dcompl C})$,

\iind i.e, $\compl C \subseteq \dcompl C$.

\iind Consider any point $a\from\int_P \dcompl C$.

\iiind Choose $i:\set{1,\ldots m}$ such that $a \in \int_P\, (X_1,\ldots
X_{i-1},\compl{X_i})$.

\iiind Then $a \in \int_P \compl{X_i}$,
so $a \in \int_P\, (\compl{X_i})$, so $a \in \int_P \compl C$.

\iind This shows that $\forall a\ (a \in \int_P \dcompl C \imp a \in \int_P
\compl C)$,

\iind so by theorem~2.85(vii) $\dcompl C \subseteq \compl C$.

\iind Thus $\compl C = \dcompl C$.

\ind This shows that $\forall C:\cell(P)\ \compl C = \dcompl C$.

\medbreak

\ind (vi)

\ind Consider any cell $C\equiv(X_1,\ldots X_m)$ in $P$.

\iind Consider any $i,j:\set{1,\ldots m}$ such that $i < j$.

\iiind Consider any point $a$ such that $a \in \int_P\, (X_1,\ldots
X_{i-1},\compl{X_i})$ and ${a \in \int_P\, (X_1,\ldots X_{j-1},\compl{X_j})}$.

\iiiind Then $a \in \int_P \compl{X_i}$, so $a \in \ext_P X_i$,

\iiiind but also $a \in \int_P X_i$,

\iiiind which contradicts theorem~2.70(i).

\iiind This shows that $\disj((X_1,\ldots X_{i-1},\compl{X_i}), (X_1,\ldots
X_{j-1},\compl{X_j}))$.

\iind This shows that $\bigwedge_{i,j=1}^m (i < j \imp
\disj((X_1,\ldots X_{i-1},\compl{X_i}), (X_1,\ldots X_{j-1},\compl{X_j})))$.

\iind Hence $\bigwedge_{i,j=1}^m (i \ne j \imp \disj((X_1,\ldots
X_{i-1},\compl{X_i}), (X_1,\ldots X_{j-1},\compl{X_j})))$,

\iind i.e., $\disc(\dcompl C)$.

\ind This shows that $\forall C:\cell(P)\ \disc(\dcompl C)$.

\medbreak

\ind (vii)

\ind Consider any polygon $U\equiv(C_1,\ldots C_m)$ in $P$.

\iind Consider any $i:\set{1,\ldots m}$.

\iiind By theorem~2.89(iii) and part~(v), $\compl U \equiv
\compl{C_1} \cap \cdots \cap \compl{C_m} \subseteq \compl{C_i}
= \dcompl{C_i}$.

\iind This shows that $\bigwedge_{i=1}^m \compl U \subseteq
\dcompl{C_i}$.

\iind Hence by theorem~2.89(iv) $\compl U \subseteq \dcompl{C_1} \cap
\cdots \cap \dcompl{C_m} \equiv \dcompl U$.

\iind Similarly $\dcompl U \subseteq \compl U$.

\iind Thus $\compl U = \dcompl U$.

\ind This shows that $\forall U:\poly(P)\ \compl U = \dcompl U$.

\smallbreak

\ind (viii) follows from part~(vi) by theorem~2.89(vii).

\medbreak

\ind (ix)

\ind Consider any polygons $U,V$ in $P$.

\iind By theorem~2.89(iii) $V \cap \compl U \subseteq V$,

\iind so by theorem~2.87(v) $U \cup (V \cap \compl U) \subseteq U \cup V$.

\iind For the converse, consider any point $a \from \int_P V$ and
any cell $C$ in $P$ such that $a \in \int_P C$.

\iiind Then $a \in \int_P\, (C)$, where $(C)$ is the polygon consisting of the
cell $C$.

\iiind so $a \in \int_P\, V \cap (C)$,

\iiind so by theorem~2.85(xii) choose a point $b \from \int_P\, V \cap (C)$
such that $b \in \int_P U \OR b \in \ext_P U$.

\iiind Then $b \in \int_P V$ and $b \in \int_P\, (C)$, so $b \in \int_P C$.

\iiind Suppose $b \in \ext_P U$.

\iiiind By part~(iii) $b \in \int_P \compl U$,

\iiiind so $b \in \int_P\, V \cap \compl U$.

\iiind This shows that $b \in \ext_P U \imp b \in \int_P\, V \cap \compl U$.

\iiind Thus we have $b \in \int_P U \OR b \in \int_P\, V \cap \compl U$,

\iiind so $b \in \int_P\ U \cup (V \cap \compl U)$.

\iiind Thus $\exists b\from\int_P C\ b \in \int_P\ U \cup (V \cap \compl U)$.

\iind This shows that $\forall a \from \int_P V\ \forall C:\cell(P)\
(a \in \int_P C \imp \newline {\exists b\from\int_P C\ b \in \int_P\ U \cup (V
\cap \compl U)})$,

\iind i.e., $V \subseteq U \cup (V \cap \compl U)$.

\iind Theorem~2.87(iii) gives $U \subseteq U \cup (V \cap \compl U)$.

\iind Hence by theorem~2.87(iv) $U \cup V \subseteq U \cup (V \cap \compl U)$.

\iind Thus $U \cup (V \cap \compl U) = U \cup V$.

\ind This shows that $\forall U,V:\poly(P)\ U \cup (V \cap \compl U) = U \cup
V$.

\medbreak

\ind (x)

\ind Consider any polygon $U$ in $P$.

\iind Consider any point $a$ such that $a \in \int_P U$ and $a \in \int_P
\compl U$.

\iiind By part~(iii) $a \in \ext_P U$,

\iiind giving a contradiction of theorem~2.85(vi).

\iind This shows that $\NOT\exists a\ (a \in \int_P U \and a \in \int_P \compl
U)$,

\iind i.e. $\disj(U,\compl U)$.

\iind Part~(vii) says $\compl U = \dcompl U$,

\iind so by theorem~2.88(ii) $\disj(U,\dcompl U)$.

\ind This shows that $\forall U:\poly(P)\ (\disj(U, \compl U) \and
\disj(U,\dcompl U))$.

\smallbreak

This proves the theorem. \qed }

\defn A polygon $U$ in a plane $P$ is \i{bounded}, $\bounded(U)$, iff
$$ \exists n\
\exists^\text{cl} a_1,b_1,c_1\from P\ \cdots \exists^\text{cl}
a_n,b_n,c_n\from P\ U \subseteq (\tricell{a_1}{b_1}{c_1}, \ldots
\tricell{a_n}{b_n}{c_n}). $$
$\bpoly(P)$ is the set of bounded polygons in $P$. A cell $C$ in a plane is
\i{bounded}, $\bounded(C)$, iff the polygon $(C)$ is bounded.

\theorem 2.92. For any plane $P$,

\item{(i)} $\forall U,V:\poly(P)\ (U \subseteq V \and \bounded(V)
\imp \bounded(U))$

\item{(ii)} $\forall U,V:\poly(P)\ (\bounded(U \cup V) \iff \bounded(U) \and
\bounded(V))$

\item{(iii)} $\forall U\equiv(C_1,\ldots C_m):\poly(P)\ (\bounded(U) \iff
\bounded(C_1) \and \cdots \and \bounded(C_m))$

\item{(iv)} $\forall U:\poly(P)\ (\uninhab(U) \imp \bounded(U))$

\item{(v)} $\forall U:\poly(P)\ (\bounded(U) \imp \outhab(U))$

\indentedlayout{

\proof

Consider any plane $P$.

\ind (i) is immediate.

\smallskip

\ind (ii)

\ind Consider any polygons $U,V$ in $P$.

\iind By part~(i) and theorem~2.87(iii), $\bounded(U \cup V) \imp \bounded(U)
\and \bounded(V)$.

\iind Suppose $U$ and $V$ are bounded.

\iiind Choose contralinear $a_1,b_1,c_1\from P$, \dots\ contralinear
$a_m,b_m,c_m\from P$ such that $U \subseteq (\tricell{a_1}{b_1}{c_1}, \ldots
\tricell{a_m}{b_m}{c_m})$.

\iiind Choose contralinear $d_1,e_1,f_1\from P$, \dots\ contralinear
$d_n,e_n,f_n\from P$ such that $V \subseteq (\tricell{d_1}{e_1}{f_1}, \ldots
\tricell{d_n}{e_n}{f_n})$.

\iiind Then by theorem~2.87(v) $U \cup V \subseteq (\tricell{a_1}{b_1}{c_1},
\ldots \tricell{a_m}{b_m}{c_m}, \tricell{d_1}{e_1}{f_1}, \ldots \allowbreak
\tricell{d_n}{e_n}{f_n})$.

\iiind So $U \cup V$ is bounded.

\iind This shows that $\bounded(U) \and \bounded(V) \imp \bounded(U \cup V)$.

\ind This shows that $\forall U,V:\poly(P)\ (\bounded(U \cup V)
\iff \bounded(U) \and \bounded(V))$.

\medbreak

\ind (iii) follows from part~(ii), since $U = (C_1) \cup \cdots \cup (C_m)$.

\medbreak

\ind (iv) follows by theorem~2.86(iv).

\medbreak

\ind (v)

\ind Consider any bounded polygon $U$ in $P$.

\iind Choose contralinear $a_1,b_1,c_1$, \dots contralinear $a_n,b_n,c_n$ in
$P$ such that $U \subseteq (\tricell{a_1}{b_1}{c_1}, \ldots
\tricell{a_n}{b_n}{c_n})$.

\iind By theorem~2.7(iv) choose a point $d \from P$ such that $d \apart
a_1,b_1,c_1,\ldots \allowbreak a_n,b_n,c_n$.

\iind By theorem~2.7(v) choose a line $l$ such that $d \in l$ and $l \liesin P$
and $l \apart da_1,db_1,dc_1,\ldots da_n,db_n,dc_n$.

\iind Then $a_1,b_1,c_1,\ldots a_n,b_n,c_n \out l$.

\iind Define an inductive hypothesis $P_k$, for $k:\set{1,\ldots n+1}$, as
$\exists e\from l\ \bigl( d \apart e \and \forall f\ \bigl(\B(d,e,f) \imp
\bigwedge_{i=1}^{k-1} f \in \ext_P \tricell{a_i}{b_i}{c_i} \bigr) \bigr)$.

\iind Then $P_1$ is vacuously true.

\iind Consider any $k:\set{1,\ldots n}$ such that $P_k$ holds.

\iiind Choose a point $e\from l$ such that $d \apart e$ and
$\forall f\ \bigl( \B(d,e,f) \imp \bigwedge_{i=1}^{k-1} f \in \ext_P
\tricell{a_i}{b_i}{c_i} \bigr)$.

\iiind Since $a_k,b_k,c_k \out l$, by theorem~2.79(xii) choose a point $e'$ such
that $\B(d,e,e')$ and $\forall f\ (\B(d,e',f) \imp f \in \ext_P
\tricell{a_k}{b_k}{c_k})$.

\iiind Then $e' \in l$ and $d \apart e'$.

\iiind Consider any point $f$ such that $\B(d,e',f)$.

\iiiind Then $\B_4(d,e,e',f)$, so $\B(d,e,f)$,

\iiiind so $\bigwedge_{i=1}^{k-1} f \in \ext_P \tricell{a_i}{b_i}{c_i}$
and $f \in \ext_P \tricell{a_k}{b_k}{c_k}$.

\iiind This shows that $\forall f\ \bigl( \B(d,e',f) \imp
\bigwedge_{i=1}^k f \in \ext_P \tricell{a_i}{b_i}{c_i} \bigr)$.

\iiind Thus $P_{k+1}$ holds.

\iind This shows that $\forall k:\set{1,\ldots n}\ (P_k \imp P_{k+1})$.

\iind Hence by induction $P_{n+1}$ holds,

\iind so choose a point $e\from l$ such that $d \apart e$ and $\forall f\
\bigl(
\B(d,e,f) \imp \bigwedge_{i=1}^n {f \in \ext_P \tricell{a_i}{b_i}{c_i}} \bigr)$.

\iind Choose a point $f$ such that $\B(d,e,f)$.

\iind Then $\bigwedge_{i=1}^n f \in \ext_P \tricell{a_i}{b_i}{c_i}$,

\iind so $f \in \ext_P\, (\tricell{a_1}{b_1}{c_1}, \ldots
\tricell{a_n}{b_n}{c_n})$,

\iind i.e., $(\tricell{a_1}{b_1}{c_1}, \ldots \tricell{a_n}{b_n}{c_n})$ is
outhabited,

\iind so by theorem~2.86(vii) $U$ is outhabited.

\ind This shows that $\forall U:\poly(P)\ (\bounded(U) \imp \outhab(U))$.

This proves the theorem. \qed }

\theorem 2.93. For any plane $P$,

\item{(i)} $\forall a,b,c,d\from P\ (\B(a,b,d) \and c \out ad \imp (\tricell
abc, \tricell bcd) = (\tricell acd) \and \disj(\tricell abc, \tricell bcd))$

\item{(ii)} for any quadrilateral cell $\quadcell abcd$ in $P$, $(\quadcell
abcd) = (\tricell abc,\tricell acd)$ and \newline $\disj(\tricell abc,\tricell
acd)$;

\item{(iii)} any triangular cell in $P$ is bounded;

\item{(iv)} any quadrilateral cell in $P$ is bounded.

\indentedlayout{

\proof

Consider any plane $P$.

\ind (i)

\ind Consider any points $a,b,c,d\from P$ such that $\B(a,b,d)$ and $c \out ad$.

\iind Then $c \out ad = ab = bd$, so $a,c,d$ and $a,b,c$ and $b,c,d$ are
contralinear,

\iind so $\tricell acd$, $\tricell abc$ and $\tricell bcd$ are triangular cells
in $P$.

\iind Also $a,d \out bc$, so $a \simapart_{bc,P} d$.

\iind Since $\B(a,b,d)$ and $a \out cd$, theorem~2.17(vii) gives
$a \sim_{cd,P} b$.

\iind Since $\B(a,b,d)$ and $d \out ca$, theorem~2.17(vii) gives
$b \sim_{ac,P} d$.

\iind Consider any point $e \from \int_P \tricell abc$.

\iiind Then $e \sim_{ab,P} c$ and $e \sim_{bc,P} a$ and $e \sim_{ac,P} b
\sim_{ac,P} d$.

\iiind Since $ab = da$ this gives $e \sim_{da,P} c$.

\iiind Since $a \sim_{cd,P} b$ theorem~2.79(iv) gives $e \sim_{cd,P} a$.

\iiind Thus $e \in \int_P \tricell acd$.

\iind This shows that $\forall e \from \int_P \tricell abc\
e \in \int_P \tricell acd$.

\iind Consider any point $e \from \int_P \tricell bcd$.

\iiind Then $e \sim_{bc,P} d$ and $e \sim_{cd,P} b \sim_{cd,P} a$ and $e
\sim_{db,P} c$.

\iiind Since $db = da$ this gives $e \sim_{da,P} c$.

\iiind Since $b \sim_{ac,P} d$ theorem~2.79(iv) gives $e \sim_{ac,P} d$.

\iiind Thus $e \in \int_P \tricell acd$.

\iind This shows that $\forall e \from \int_P \tricell bcd\
e \in \int_P \tricell acd$.

\iind Thus $\forall e \from \int_P\, (\tricell abc, \tricell bcd)\
e \in \int_P\, (\tricell acd)$.

\iind Hence by theorem~2.85(vii) $(\tricell abc, \tricell bcd) \subseteq
(\tricell acd)$.

\iind Consider any point $e \from \int_P\, (\tricell acd)$ and any cell $C$ in
$P$ such that $e \in \int_P C$.

\iiind Then $e \in \int_P C \cap (\tricell acd)$,

\iiind so by theorem~2.72(xi) choose a point $f \from \int_P C\cap (\tricell
acd)$ such that $f \out bc$.

\iiind Then $f \in \int_P C$ and $f \in \int_P \tricell acd$,

\iiind so $f \in P$ and $f \sim_{ac,P} d \sim_{ac,P} b$ and $f \sim_{cd,P} a
\sim_{cd,P} b$ and $f \sim_{da,P} c$,

\iiind and since $da = ab = db$ this gives $f \sim_{ab,P} c$ and
$f \sim_{db,P} c$.

\iiind Since $f \out bc$ we have $f \sim_{bc,P} a \OR f \sim_{bc,P} d$,

\iiind so $f \in \int_P \tricell abc \OR f \in \int_P \tricell bcd$,

\iiind so $f \in \int_P\, (\tricell abc, \tricell bcd)$.

\iiind Thus $\exists f \from \int_P C\ f \in \int_P\, (\tricell abc, \tricell
bcd)$.

\iind This shows that $\forall e \from \int_P\, (\tricell acd)\ \forall
C:\cell(P)\ (e \in \int_P C \imp {\exists f \from \int_P C}\ {f \in \int_P\,
(\tricell abc, \tricell bcd)})$.

\iind This means that $(\tricell acd) \subseteq (\tricell abc, \tricell bcd)$.

\iind Thus $(\tricell abc, \tricell bcd) = (\tricell acd)$.

\iind Consider any point $e$ such that $e \in \int_P \tricell abc$ and $e \in
\int_P \tricell bcd$.

\iiind Then $e \sim_{bc,P} a$ and $e \sim_{bc,P} d$,

\iiind which contradicts $a \simapart_{bc,P} d$.

\iind This shows that $\NOT\exists e\ (e \in \int_P \tricell abc \and e \in
\int_P \tricell bcd)$,

\iind i.e., $\disj(\tricell abc, \tricell bcd)$.

\ind This shows that $\forall a,b,c,d\from P\ (\B(a,b,d) \and c \out ad \imp
{(\tricell abc, \tricell bcd) = (\tricell acd)} \and \disj(\tricell abc,
\tricell bcd))$.

\medbreak

\ind (ii)

\ind Consider any quadrilateral cell $\quadcell abcd$ in $P$.

\iind Then $b \simapart_{ac,P} d$,

\iind so $b,d \out ac$, so $\tricell abc$ and $\tricell acd$ are triangular
cells in $P$.

\iind Also $c \sim_{ab,P} d$ and $d \sim_{bc,P} a$ and $a \sim_{cd,P} b$ and $b
\sim_{da,P} c$.

\iind Consider any point $e \from \int_P\, (\quadcell abcd)$ and any cell $C$ in
$P$ such that $e \in \int_P C$.

\iiind Then $e \in \int_P C \cap \quadcell abcd$,

\iiind so by theorem~2.72(xv) choose a point $f \from \int_P C \cap
\quadcell abcd$ such that $f \out ac$.

\iiind Then $f \in \int_P C$ and $f \in \int_P \quadcell abcd$,

\iiind so $f \sim_{ab,P} c$ and $f \sim_{bc,P} d \sim_{bc,P} a$ and
$f \sim_{cd,P} a$ and $f \sim_{da,P} b \sim_{da,P} c$.

\iiind Also $f \in P$, so $f \sim_{ac,P} b \OR f \sim_{ac,P} d$,

\iiind so $f \in \int_P \tricell abc \OR f \in \int_P \tricell acd$,

\iiind so $f \in \int_P\, (\tricell abc, \tricell acd)$.

\iiind Thus $\exists f\from \int_P C\ f \in \int_P\, (\tricell abc, \tricell
acd)$.

\iind This shows that $\forall e \from \int_P\, (\quadcell abcd)\ \forall
C:\cell(P)\ (e \in \int_P C \imp {\exists f\from \int_P C}\ {f \in \int_P\,
(\tricell abc, \tricell acd)})$.

\iind This means that $(\quadcell abcd) \subseteq (\tricell abc, \tricell acd)$.

\iind Consider any point $e \from \int_P \tricell abc$.

\iiind Then $e \sim_{ab,P} c$ and $e \sim_{bc,P} a \sim_{bc,P} d$ and $e
\sim_{ca,P} b$.

\iiind Since $a \sim_{cd,P} b$ theorem~2.79(iv) gives $e \sim_{cd,P} a$.

\iiind Since $b \sim_{da,P} c$ theorem~2.79(iv) gives $e \sim_{da,P} b$.

\iiind Thus $e \in \int_P \quadcell abcd$.

\iind This shows that $\forall e\from \int_P \tricell abc\ e \in
\int_P \quadcell abcd$.

\iind Consider any point $e \from \int_P \tricell acd$.

\iiind Then $e \sim_{ac,P} d$ and $e \sim_{cd,P} a$ and $e
\sim_{da,P} c \sim_{da,P} b$.

\iiind Since $d \sim_{bc,P} a$ theorem~2.79(iv) gives $e \sim_{bc,P} d$.

\iiind Since $c \sim_{ab,P} d$ theorem~2.79(iv) gives $e \sim_{ab,P} c$.

\iiind Thus $e \in \int_P \quadcell abcd$.

\iind This shows that $\forall e\from \int_P \tricell acd\ e \in \int_P
\quadcell abcd$.

\iind Hence $\forall e\from \int_P\, (\tricell abc,\tricell acd)\ e \in
\int_P\, (\quadcell abcd)$,

\iind so by theorem~2.85(vii) $(\tricell abc,\tricell acd) \subseteq
(\quadcell abcd)$.

\iind Thus $(\quadcell abcd) = (\tricell abc,\tricell acd)$.

\iind Consider any point $e$ such that $e \in \int_P \tricell abc$ and $e \in
\int_P \tricell acd$.

\iiind Then $e \sim_{ac,P} b$ and $e \sim_{ac,P} d$,

\iiind which contradicts $b \simapart_{ac,P} d$.

\iind This shows that $\NOT\exists e\ (e \in \int_P \tricell abc \and e \in
\int_P \tricell acd)$,

\iind i.e., $\disj(\tricell abc, \tricell acd)$;

\ind This proves part~(ii).

\medbreak

\ind (iii)

\ind Consider any contralinear points $a,b,c\from P$.

\iind Then $(\tricell abc) \subseteq (\tricell abc)$,

\iind so $\tricell abc$ is bounded.

\ind This shows that any triangular cell in $P$ is bounded.

\medbreak

\ind (iv)

\ind Consider any quadrilateral cell $\quadcell abcd$ in $P$.

\iind Then $b,d \out ac$, i.e., $a,b,c$ and $a,c,d$ are contralinear,

\iind and by part~(ii) $(\quadcell abcd) \subseteq (\tricell abc,\tricell acd)$,

\iind so $\quadcell abcd$ is bounded.

\ind This shows that any quadrilateral cell in $P$ is bounded.

This proves the theorem. \qed }

\theorem 2.94. For any plane $P$ and any points $a,b,c,d,e\from P$ such that
$\B(a,c,d)$ and $\B(a,b,e)$ and $a,b,c$ are contralinear and $\quadcell bcde$ is
a quadrilateral cell,

\item{(i)} $a,d,e$ are contralinear and $(\tricell abc, \quadcell bcde) =
(\tricell ade)$,

\item{(ii)} $\disj(\tricell abc, \quadcell bcde)$.

\indentedlayout{

\proof

Consider any plane $P$ and any such points $a,b,c,d,e$.

\ind (i)

\ind Then $b \out ca = ad$, so $d \out ab=ae$, so $a,d,e$ are contralinear.

\ind So
$$\hskip-9pt\eqqalign\ {
(\tricell abc, \quadcell bcde)
&= (\tricell abc) \cup (\quadcell bcde) &\cr
&= (\tricell abc) \cup (\tricell bcd,\quadcell bde)
&\text{by theorem~2.93(ii)} \cr
&= (\tricell abc,\tricell bcd) \cup (\quadcell bde)
&\cr
&= (\tricell abd) \cup (\quadcell bde)
&\hskip-26pt\text{by theorem~2.93(i), since $\B(a,c,d)$ and $b \out ad$} \cr
&= (\tricell abd,\quadcell bde) &\cr
&= (\tricell ade)
&\hskip-26pt\text{by theorem~2.93(i), since $\B(a,b,e)$ and $d \out ae$.} \cr
}$$

\medbreak

\ind (ii)

\ind Consider any point $f$ such that $f \in \int_P \tricell abc$ and
$f \in \int_P \quadcell bcde$.

\iind Then $f \sim_{bc,P} a$ and $f \sim_{bc,P} d$.

\iind On the other hand since $\B(a,c,d)$ and $a,d \out bc$ we have $a
\simapart_{bc,P} d$.

\iind This is a contradiction.

\ind This shows that $\NOT\exists f\ (f \in \int_P \tricell abc \and
f \in \int_P \quadcell bcde)$,

\ind i.e., $\disj(\tricell abc, \quadcell bcde)$.

This proves the theorem. \qed }

\theorem 2.95. For any plane $P$ and any points $a,b,c,d,e\from P$ such that
$\B(a,b,e)$ and $a,b,c$ are contralinear,

\item{(i)} if $\quadcell acde$ is a quadrilateral cell then so is
$\quadcell bcde$,

\item{(ii)} if $a \sim_{cd,P} b$ and $\quadcell bcde$ is a quadrilateral cell
then so is $\quadcell acde$,

\item{(iii)} if $\quadcell acde$ is a quadrilateral cell then $(\tricell abc,
\quadcell bcde) = (\quadcell acde)$,

\item{(iv)} if $\quadcell bcde$ is a quadrilateral cell then $\disj(\tricell
abc, \quadcell bcde)$.

\indentedlayout{

\proof

Consider any plane $P$ and any such points $a,b,c,d,e\from P$ such that
$\B(a,b,e)$ and $a,b,c$ are contralinear.

\ind Note that $c \out ab = ae$, so $a \out ce$.

\ind (i)

\ind Suppose $\quadcell acde$ is a quadrilateral cell.

\iind Then $c \sim_{ae,P} d$, so $d \out ae = ab = be$, so $e \out ad$ and
$a,e \out bd$,

\iind and
$$\eqqalign\quad{
b &\sim_{ce,P} a
&\text{by theorem~2.17(vii), since $\B(a,b,e)$ and $a \out ce$} \cr
&\simapart_{ce,P} d &\text{since $\quadcell acde$ is a quadrilateral cell.~(1)}
\cr
}$$

\iind Also, since $\quadcell acde$ is a quadrilateral cell, $a \sim_{cd,P} e$,

\iind so since $\B(a,b,e)$ theorem~2.17(vi) gives $a \sim_{cd,P} b$,
\iind and $$\eqqalign\quad{ b &\sim_{ad,P} e &\text{by theorem~2.17(vii), since
$\B(a,b,e)$ and $e \out ad$} \cr &\simapart_{ad,P} c &\text{since $\quadcell
acde$ is a quadrilateral cell.} \cr }$$

\iind Then
$$\eqqalign\quad{
c &\sim_{bd,P} a &\text{by theorem~2.24(ii)} \cr
&\simapart_{bd,P} e &\text{since $\B(a,b,e)$ and $a,e \out bd$.~(2)} \cr
}$$

\iind By (1) and (2), $\quadcell bcde$ is a quadrilateral cell.

\ind This shows that if $\quadcell acde$ is a quadrilateral cell then so is
$\quadcell bcde$.

\medbreak

\ind (ii)

\ind Suppose $a \sim_{cd,P} b$ and $\quadcell bcde$ is a quadrilateral cell.

\iind Then $c \sim_{be,P} d$, so $d \out be = ab$, so $a,e \out bd$ and $b \out
ad$,

\iind and
$$\eqqalign\quad{
a &\sim_{ce,P} b
&\text{by theorem~2.17(vii), since $\B(a,b,e)$ and $a \out ce$} \cr
&\simapart_{ce,P} d
&\text{since $\quadcell bcde$ is a quadrilateral cell.~(1)} \cr
}$$

\iind Also
$$\eqqalign\quad{
a &\simapart_{bd,P} e &\text{since $\B(a,b,e)$ and $a,e \out bd$} \cr
&\simapart_{bd,P} c
&\text{since $\quadcell bcde$ is a quadrilateral cell,} \cr
}$$

\iind so
$$\eqqalign\quad{
c &\simapart_{ad,P} b
&\text{by theorem~2.24(ii), since $a \sim_{cd,P} b$ and $a \sim_{bd,P} c$} \cr
&\sim_{ad,P} e
&\text{by theorem~2.17(vii), since $\B(a,b,e)$ and $b \out ad$.~(2)} \cr
}$$

\iind By (1) and (2), $\quadcell acde$ is a quadrilateral cell.

\ind This shows that if $a \sim_{cd,P} b$ and $\quadcell bcde$ is a
quadrilateral cell then so is $\quadcell acde$.

\medbreak

\ind (iii)

\ind Suppose $\quadcell acde$ is a quadrilateral cell.

\iind By part~(i) $\quadcell bcde$ is also a quadrilateral cell.

\iind Also $d \sim_{ac,P} e$, so $e \out ac$.

\iind Then
$$\eqqalign\quad{
(\tricell abc, \quadcell bcde)
&= (\tricell abc) \cup (\quadcell bcde) &\cr
&= (\tricell abc) \cup (\tricell bce) \cup (\tricell cde)
&\text{by theorem~2.93(ii)} \cr
&= (\tricell abc,\tricell bce) \cup (\tricell cde) &\cr
&= (\tricell ace) \cup (\tricell cde)
&\text{by theorem~2.93(i)} \cr
&= (\tricell ace,\tricell cde) &\cr
&= (\quadcell acde)
&\text{by theorem~2.93(ii).} \cr
}$$

\ind This shows that if $\quadcell acde$ is a quadrilateral cell then
$(\tricell abc, \quadcell bcde) = (\quadcell acde)$.

\medbreak

\ind (iv)

\ind Suppose $\quadcell bcde$ is a quadrilateral cell.

\iind Consider any point $f$ such that $f \in \int_P \tricell abc$ and $f \in
\int_P \quadcell bcde$.

\iiind Then $a \sim_{bc,P} f \sim_{bc,P} d \sim_{bc,P} e$.

\iiind On the other hand since $\B(a,b,e)$ and $a,e \out bc$ we have $a
\simapart_{bc,P} e$.

\iiind This is a contradiction.

\iind This shows that $\NOT\exists f\ (f \in \int_P \tricell abc \and f \in
\int_P \quadcell bcde)$,

\iind i.e., $\disj(\tricell abc, \quadcell bcde)$.

\ind This shows that if $\quadcell bcde$ is a quadrilateral cell then
$\disj(\tricell abc, \quadcell bcde)$.

This proves the theorem. \qed }

\theorem 2.96. For any pointed cell $C$, with vertices $b_0,\ldots b_{n-1}$,
and for any $i:\Z_n$,

\item{(i)} $\disc(T_{i+1}, T_{i+2}, \ldots T_{i-2})$

\item{(ii)} $(C) = (T_{i+1}, T_{i+2}, \ldots T_{i-2})$

\item{(iii)} $\forall d\from P\ (d \in \ext_P C \iff d \in \ext_P T_{i+1} \and d
\in \ext_P T_{i+2} \and \cdots \and d \in \ext_P T_{i-2})$

\medbreak\f
where, for each $j:\Z_n$ such that $j \ne i-1,i$, $T_j$ is the triangular cell
$\tricell{b_i}{b_j}{b_{j+1}}$, and $(T_{i+1}, T_{i+2}, \ldots T_{i-2})$ is the
polygon consisting of all these triangular cells.

\indentedlayout{

\proof

Consider any pointed cell $C$ in a plane $P$, with vertices $b_0,\ldots
b_{n-1}$, and any $i:\Z_n$.

\ind (i)

\ind Consider any unequal $j,k:\Z_n$ such that $j,k \ne i-1,1$.

\iind Consider any point $c$ such that $c \in \int_P T_j$ and $c \in \int_P
T_k$.

\iiind Recall the order $<$ on $\Z_n$ and theorem~2.81.

\iiind Now $j-i < k-i \OR k-i < j-i$.

\iiind Suppose $j-i < k-i$.

\iiiind Then $j+1-i \le k-i$.

\iiiind Suppose $j+1-i = k-i$.

\iiiiind Thus $j+1=k$.

\iiiiind Now $0 < j-i < k-i < k+1-i$, i.e., $\ordered(i,j,k,k+1)$,

\iiiiind so
$$\eqqalign\quad{
c &\sim_{b_ib_k,P} b_j &\text{since $j+1=k$ and $c \in \int_P T_j$} \cr
&\simapart_{b_ib_k,P} b_{k+1} &\text{since $\ordered(i,j,k,k+1)$.} \cr
}$$

\iiiind This shows that $j+1-i = k-i \imp c \simapart_{b_ib_k,P} b_{k+1}$.

\iiiind Suppose $j+1-i < k-i$.

\iiiiind Thus $0 < j-i < j+1-i < k-i < k+1-i$,

\iiiiind so $\ordered(i,j,j+1,k)$ and $\ordered(i,j+1,k,k+1)$.

\iiiiind So
$$\hskip-6pt\eqqalign{}{
c &\sim_{b_ib_j,P} b_{j+1} &\text{since $c \in \int_P T_j$} \cr
&\sim_{b_ib_j,P} b_k
&\text{by theorem~2.82(i), since $\ordered(i,j,j+1,k)$.} \cr
}$$

\iiiiind But also
$$\eqqalign\quad{
c &\sim_{b_ib_{j+1},P} b_j &\text{since $c \in \int_P T_j$} \cr
&\simapart_{b_ib_{j+1},P} b_k &\text{since $\ordered(i,j,j+1,k)$.} \cr
}$$

\iiiiind Hence
$$\eqqalign\quad{
c &\sim_{b_ib_k,P} b_{j+1} &\text{by theorem~2.24(iv), from the preceding two}
\cr
&\simapart_{b_ib_k,P} b_{k+1} &\text{since $\ordered(i,j+1,k,k+1)$.} \cr
}$$

\iiiind This shows that $j+1-i < k-i \imp c \simapart_{b_ib_k,P} b_{k+1}$.

\iiiind Thus in both cases $c \simapart_{b_ib_k,P} b_{k+1}$.

\iiiind On the other hand, since $c \in \int_P T_k$ we have $c \sim_{b_ib_k,P}
b_{k+1}$.

\iiiind This is a contradiction.

\iiind This shows that $T_j$ and $T_k$ are disjoint.

\iind This shows that $j-i < k-i \imp \disj(T_j,T_k)$.

\iind Similarly $k-i < j-i \imp \disj(T_k,T_j)$.

\iind Thus in both cases $\disj(T_j,T_k)$.

\ind This shows that $(T_{i+1}, T_{i+2}, \ldots T_{i-2})$ is discrete.

\medbreak

\ind (ii)

\ind Consider any point $c \from \int_P\, (C)$ and any cell $D$ in $P$ such that
$c \in \int_P D$.

\iind Then $c \in \int_P\, C \cap D$,

\iind so by theorem~2.72(xv) choose a point $d\from\int_P\, C \cap D$ such
that $d \out b_ib_{i+2}, b_ib_{i+3}, \ldots b_ib_{i-2}$.

\iind Then $d \in \int_P C$ and $d \in \int_P D$.

\iind Consider any $j:\Z_n$ such that $j \ne i-1,i,i+1$.

\iiind Then $d \out b_ib_j$.

\iiind Since $\ordered(i,j-1,j,j+1)$ we have $b_{j-1} \simapart_{b_ib_j,P}
b_{j+1}$,

\iiind so $d \sim_{b_ib_j,P} b_{j-1}; b_{j+1}$.

\iind This shows that $\forall j\ (j \ne i-1,i,i+1 \imp d \sim_{b_ib_j,P}
b_{j-1}; b_{j+1})$.

\iind Since $d \in \int_P C$ theorem~2.82(iv) gives $d \sim_{b_ib_{i+1},P}
b_{i+2}$ and $d \sim_{b_ib_{i-1},P} b_{i-2}$.

\iind Let us write $d \sim_{b_ib_j,P} b_{j-1}$ as $D_j$ and
$d \sim_{b_ib_j,P} b_{j+1}$ as $U_j$.

\iind We have $\forall j\ (j \ne i-1,i,i+1 \imp D_j \OR U_j)$ and $U_{i+1}$ and
$D_{i-1}$.

\iind Thus choose $j\ne i-1,i$ such that $U_j$ and $D_{j+1}$,

\iind i.e., $d \sim_{b_ib_j,P} b_{j+1}$ and $d \sim_{b_ib_{j+1},P} b_j$.

\iind Also, theorem~2.82(iv) gives $d \sim_{b_jb_{j+1}} b_i$.

\iind Thus $d \in \int_P T_j$,

\iind so $d \in \int_P\, (T_{i+1}, T_{i+2}, \ldots T_{i-2})$.

\iind Thus $\exists d\from\int_P D\ d \in \int_P\, (T_{i+1}, T_{i+2}, \ldots
T_{i-2})$.

\ind This shows that $\forall c\from\int_P\, (C)\ \forall D:\cell(P)\ (c \in
\int_P D \imp \newline
\exists d\from\int_P D\ d \in \int_P\, (T_{i+1}, T_{i+2}, \ldots T_{i-2}))$.

\ind i.e., $(C) \subseteq (T_{i+1}, T_{i+2}, \ldots T_{i-2})$.

\ind Conversely consider any point $c \from \int_P\, (T_{i+1}, T_{i+2}, \ldots
T_{i-2})$.

\iind Choose $j \ne i-1,i$ such that $c \in \int_P T_j$.

\iind Consider any $k:\Z_n$.

\iiind Now $k-i < j-i \OR k-i=j-i \OR j-i < k-i$.

\iiind Suppose $k-i < j-i$.

\iiiind Then $k+1-i \le j-i$ and $k \ne i-1$ and $k \ne j$.

\iiiind Suppose $i = k = j-1$.

\iiiiind Since $c \in \int_P T_j$ we have $c \sim_{b_ib_j,P} b_{j+1}$,

\iiiiind i.e., $c \sim_{b_kb_{k+1},P} b_{k+2}$.

\iiiind This shows that $i = k = j-1 \imp c \sim_{b_kb_{k+1},P} b_{k+2}$.

\iiiind Suppose $i = k \ne j-1$.

\iiiiind Then (since $j \ne i-1$) $0 < 1 < j-k < j+1-k$,

\iiiiind i.e., $\ordered(k,k+1,j,j+1)$,

\iiiiind so by theorem~2.82(i) $b_j \sim_{b_kb_{k+1},P} b_{j+1}$,

\iiiiind so since $c \in \int_P T_j$ theorem~2.79(iv) gives \newline
$c \sim_{b_kb_{k+1},P} b_j \sim_{b_kb_{k+1},P} b_{k+2}$.

\iiiind This shows that $i = k \ne j-1 \imp c \sim_{b_kb_{k+1},P} b_{k+2}$.

\iiiind Suppose $i \ne k = j-1$.

\iiiiind Then (since $j \ne i-1$) $0 < k-i < j-i < j+1-i$,

\iiiiind i.e., $\ordered(i,k,k+1,j+1)$,

\iiiiind so by theorem~2.82(i) $b_i \sim_{b_kb_{k+1},P} b_{j+1}$,

\iiiiind so since $c \in \int_P T_j$ theorem~2.79(iv) gives \newline
$c \sim_{b_kb_{k+1},P} b_i \sim_{b_kb_{k+1},P} b_{k+2}$.

\iiiind This shows that $i \ne k = j-1 \imp c \sim_{b_kb_{k+1},P} b_{k+2}$.

\iiiind Suppose $i \ne k \ne j-1$.

\iiiiind Then (since $j,k \ne i-1$) $0 < k-i < k+1-i < j-i < j+1-i$,

\iiiiind i.e., $\ordered(i,k,k+1,j,j+1)$,

\iiiiind so by theorem~2.82(i) $b_i \sim_{b_kb_{k+1},P} b_j,b_{j+1}$,

\iiiiind so since $c \in \int_P T_j$ theorem~2.79(vi) gives \newline
$c \sim_{b_kb_{k+1},P} b_i \sim_{b_kb_{k+1},P} b_{k+2}$.

\iiiind This shows that $i \ne k \ne j-1 \imp c \sim_{b_kb_{k+1},P} b_{k+2}$.

\iiiind Thus in all four cases $c \sim_{b_kb_{k+1},P} b_{k+2}$.

\iiind This shows that $k-i < j-i \imp c \sim_{b_kb_{k+1},P} b_{k+2}$.

\iiind Suppose $k-i=j-i$.

\iiiind Then $k=j$.

\iiiind Since $c \in \int_P T_j$ we have $c \sim_{b_kb_{k+1},P} b_i
\sim_{b_kb_{k+1},P} b_{k+2}$.

\iiind This shows that $k=j \imp c \sim_{b_kb_{k+1},P} b_{k+2}$.

\iiind Suppose $j-i < k-i$.

\iiiind Then $j+1-i \le k-i$ and $i,j \ne k$.

\iiiind Suppose $j+1 = k = i-1$.

\iiiiind Since $c \in \int_P T_j$ we have $c \sim_{b_{j+1}b_i,P} b_j
\sim_{b_kb_{k+1},P} b_{k+2}$.

\iiiind This shows that $j+1 = k = i-1 \imp c \sim_{b_kb_{k+1},P} b_{k+2}$.

\iiiind Suppose $j+1 = k \ne i-1$.

\iiiiind Then (since $j \ne i$) $0 < j-i < k-i < k+1-i$,

\iiiiind i.e., $\ordered(i,j,k,k+1)$,

\iiiiind so by theorem~2.82(i) $b_i \sim_{b_kb_{k+1},P} b_j$,

\iiiiind so since $c \in \int_P T_j$ theorem~2.79(iv) gives \newline
$c \sim_{b_kb_{k+1},P} b_i \sim_{b_kb_{k+1},P} b_{k+2}$.

\iiiind This shows that $j+1 = k \ne i-1 \imp c \sim_{b_kb_{k+1},P} b_{k+2}$.

\iiiind Suppose $j+1 \ne k = i-1$.

\iiiiind Then (since $j \ne i = k+1$) $0 < 1 < k-j < k+1-j$,

\iiiiind i.e., $\ordered(j,j+1,k,k+1)$,

\iiiiind so by theorem~2.82(i) $b_j \sim_{b_kb_{k+1},P} b_{j+1}$,

\iiiiind so since $c \in \int_P T_j$ theorem~2.79(iv) gives \newline
$c \sim_{b_kb_{k+1},P} b_j \sim_{b_kb_{k+1},P} b_{k+2}$.

\iiiind This shows that $j+1 \ne k = i-1 \imp c \sim_{b_kb_{k+1},P} b_{k+2}$.

\iiiind Suppose $j+1 \ne k \ne i-1$.

\iiiiind Then (since $j \ne i-1,i$) $0 < j-i < j+1-i < k-i < k+1-i$,

\iiiiind i.e., $\ordered(i,j,j+1,k,k+1)$,

\iiiiind so by theorem~2.82(i) $b_i \sim_{b_kb_{k+1},P} b_j,b_{j+1}$,

\iiiiind so since $c \in \int_P T_j$ theorem~2.79(vi) gives \newline
$c \sim_{b_kb_{k+1},P} b_i \sim_{b_kb_{k+1},P} b_{k+2}$.

\iiiind This shows that $j+1 \ne k \ne i-1 \imp c \sim_{b_kb_{k+1},P} b_{k+2}$.

\iiiind Thus in all four cases $c \sim_{b_kb_{k+1},P} b_{k+2}$.

\iiind This shows that $j-i < k-i \imp c \sim_{b_kb_{k+1},P} b_{k+2}$.

\iiind Thus in all three cases $c \sim_{b_kb_{k+1},P} b_{k+2}$.

\iind This shows that $\forall k\ c \sim_{b_kb_{k+1},P} b_{k+2}$,

\iind so $c \in \int_P C$, so $c \in \int_P\, (C)$.

\ind This shows that $\forall c\from\int_P\, (T_{i+1}, T_{i+2}, \ldots
T_{i-2})\ c \in \int_P\, (C)$.

\ind Hence by theorem~2.85(vii) $(T_{i+1}, T_{i+2}, \ldots
T_{i-2}) \subseteq (C)$.

\ind Thus $(C) = (T_{i+1}, T_{i+2}, \ldots T_{i-2})$.

\medbreak

\ind (iii)

\ind Consider any point $d \from P$.

\iind Suppose $d \in \ext_P C$.

\iiind Then choose $k:\Z_n$ such that $d \simapart_{b_kb_{k+1},P} b_{k+2}$.

\iiind Consider any $j:\Z_n$ not equal to $i-1$ or $i$.

\iiiind If $i=k;k+1$ then $b_i \in b_kb_{k+1}$; otherwise $b_i
\sim_{b_kb_{k+1},P} b_{k+2}$.

\iiiind Similarly $b_j \in b_kb_{k+1} \OR b_j \sim_{b_kb_{k+1},P} b_{k+2}$ and
$b_{j+1} \in b_kb_{k+1} \OR b_{j+1} \sim_{b_kb_{k+1},P} b_{k+2}$.

\iiiind So by theorem~2.79(viii) $T_j \subseteq ((b_kb_{k+1},b_{k+2}))$.

\iiiind By theorem~2.79(iii) $T_j$ is inhabited,

\iiiind and $d \in \ext_P\, ((b_kb_{k+1},b_{k+2}))$,

\iiiind so by theorem~2.75(iv) $d \in \ext_P T_j$.

\iiind This shows that $\forall j:\Z_n\sm\set{i-1,i}\ d \in \ext_P T_j$.

\iind This shows that $d \in \ext_P C \imp \forall j:\Z_n\sm\set{i-1,i}\ d \in
\ext_P T_j$.

\iind Conversely suppose $\forall j:\Z_n\sm\set{i-1,i}\ d \in \ext_P T_j$.

\iiind Define an inductive hypothesis $P_j$, for any $j:\Z_n\sm\set{i,i+1}$, as
$d \in \ext_P C \OR d \simapart_{b_ib_j,P} b_{j-1}$.

\iiind By hypothesis $d \in \ext_P \tricell{b_i}{b_{i+1}}{b_{i+2}}$,

\iiind so $d \simapart_{b_ib_{i+1},P} b_{i+2} \OR d
\simapart_{b_{i+1}b_{i+2},P} b_i \OR d \simapart_{b_ib_{i+2},P} b_{i+1}$,

\iiind so $d \in \ext_P C \OR d \simapart_{b_ib_{i+2},P} b_{i+1}$, i.e.,
$P_{i+2}$.

\iiind Consider any $j:\Z_n\sm\set{i-1,i,i+1}$ such that $P_j$ holds.

\iiiind Thus $d \in \ext_P C \OR d \simapart_{b_ib_j,P} b_{j-1}$.

\iiiind Suppose $d \simapart_{b_ib_j,P} b_{j-1}$.

\iiiiind By hypothesis $d \in \ext_P \tricell{b_i}{b_j}{b_{j+1}}$,

\iiiiind so $d \simapart_{b_ib_j,P} b_{j+1} \OR d \simapart_{b_jb_{j+1},P} b_i
\OR d \simapart_{b_ib_{j+1},P} b_j$.

\iiiiind The first disjunct, $d \simapart_{b_ib_j,P} b_{j+1}$, is incompatible
with the hypothesis $d \simapart_{b_ib_j,P} b_{j-1}$, since $b_{j-1}
\simapart_{b_ib_j,P} b_{j+1}$.

\iiiiind The second disjunct, $d \simapart_{b_jb_{j+1},P} b_i$, implies $d \in
\ext_P C$.

\iiiiind Hence $d \in \ext_P C \OR d \simapart_{b_ib_{j+1},P} b_j$.

\iiiind This shows that $d \simapart_{b_ib_j,P} b_{j-1} \imp d \in \ext_P C \OR
d \simapart_{b_ib_{j+1},P} b_j$.

\iiiind Combining the two cases, $d \in \ext_P C \OR d
\simapart_{b_ib_{j+1},P} b_j$, i.e., $P_{j+1}$.

\iiind This shows that $\forall j:\Z_n\sm\set{i-1,i,i+1}\ (P_j \imp P_{j+1})$.

\iiind Hence by induction $P_{i-1}$ holds,

\iiind i.e., $d \in \ext_P C \OR d \simapart_{b_ib_{i-1},P} b_{i-2}$.

\iiind But $d \simapart_{b_ib_{i-1},P} b_{i-2}$ implies $d \in \ext_P C$,

\iiind so in either case $d \in \ext_P C$.

\iind This shows that $\forall j:\Z_n\sm\set{i-1,i}\ d \in \ext_P T_j \imp
d \in \ext_P C$.

\ind This shows that $\forall d\from P\ (d \in \ext_P C \iff d \in \ext_P
T_{i+1} \and d \in \ext_P T_{i+2} \and \cdots \and d \in \ext_P T_{i-2})$.

This proves the theorem. \qed }

\defn For any $i,j:\Z_n$ define
$$ \closeopen{i,j} = \comp{k}{k-i < j-i} = \comp{k}{0 < i-j \le k-j}
= \comp{k}{0 < j-k \le j-i}. $$

\medskip\f
(Thus $\closeopen{i,j}$ consists of all indices from $i$ to $j$, in cyclic
order, including $i$ but not $j$. If $i=j$ then it is empty.)

\defn For any $i,j,k,l:\Z_n$ define
$$\eqalign{
\wordered(i,k,j,l) \iff
& k-i < j-i < l-i \OR j-k < l-k < i-k \OR \cr
&l-j < i-j < k-j \OR i-l < k-l < j-l \OR \cr
& l-i < j-i < k-i \OR j-l < k-l < i-l \OR \cr
&k-j < i-j < l-j \OR i-k < l-k < j-k.
}$$
(This holds iff the four indices occur in the cyclic order $i,k,j,l$ or the
reverse order $l,j,k,i$, allowing two of the indices (but no more) to be equal.
The idea of this is that $\wordered(i,k,j,l)$ holds iff $b_ib_j$ meets $b_kb_l$
in the interior or on the boundary of the pointed cell.)

\theorem 2.97.

\item{(i)} The three definitions of $\closeopen{i,j}$ are equivalent.

\item{(ii)} $\forall i\ \closeopen{i,i} = \emptyset$

\item{(iii)} $\forall i,j,k,l\ (\wordered(i,k,j,l) \imp i \ne j \and k \ne l)$

\indentedlayout{

\proof

(i)

Consider any $i,j:\Z_n$.

\ind Consider any $k:\Z_n$.

\iind Then
$$\kern-15pt\eqqalign\ {
k-i < j-i
&\iff 0 \le k-i < -(i-j) &\cr
&\iff 0 < i-j \le 0+(i-j) \le (k-i)+(i-j) &\text{by theorem~2.81(ii)} \cr
&\iff 0 < i-j \le k-j &\cr
&\iff 0 < j-k \le j-i &\text{by theorem~2.81(i).}\cr
}$$

\ind This shows that $\comp{k}{k-i < j-i} = \comp{k}{0 < i-j \le k-j} =
\comp{k}{0 < j-k \le j-i}$.

This shows that the three definitions of $\closeopen{i,j}$ are equivalent.

\medbreak

(ii,iii) are immediate. \qed }

\theorem 2.98. For any pointed cell $C$ in a plane $P$, with vertices
$b_0,\ldots b_{n-1}$,

\item{(i)} $C$ is bounded,

\item{(ii)} assuming lsCPH, $\forall^\#d,e\from P\ \exists f\ (\B(d,e,f) \and
\forall g\ (\B(d,f,g) \imp {g \in \ext_P C}))$.

\indentedlayout{

\proof

Consider any such cell $C$.

\ind (i) follows immediately from theorem~2.96(ii).

\medbreak

\ind (ii) (Assuming lsCPH)

\ind Choose $i:\Z_n$.

\ind By theorem~2.96(ii) $(C) = (T_{i+1},\ldots T_{i-2})$.

\ind Consider any separate points $d,e \from P$.

\iind Define an inductive hypothesis $P_r$, for any $r:\closeopen{i+1,i}$, as
$\exists f\ (\B(d,e,f) \and \forall g\ (\B(d,f,g) \imp {\forall
j:\closeopen{i+1,r}\ g \in \ext_P T_j}))$.

\iind Then $P_{i+1}$ is trivially true.

\iind Consider any $r:\closeopen{i+1,i-1}$ such that $P_r$ holds.

\iiind Then choose a point $f$ such that $\B(d,e,f)$ and $\forall g\ (\B(d,f,g)
\imp {\forall j:\closeopen{i+1,r}\ g \in \ext_P T_j})$.

\iiind By theorem~2.79(xiii) (using lsCPH) choose a point $f'$ such that
$\B(e,f,f')$ and $\forall g\ (\B(e,f',g) \imp g \in \ext_P T_r)$.

\iiind Then $\B_4(d,e,f,f')$, so $\B(d,f,f')$ and $\B(d,e,f')$.

\iiind Consider any point $g$ such that $\B(d,f',g)$.

\iiiind Then $\B_4(d,f,f',g)$, so $\B(d,f,g)$,

\iiiind so $\forall j:\closeopen{i+1,r}\ g \in \ext_P T_j$.

\iiiind Also $\B_4(d,e,f',g)$, so $\B(e,f',g)$,

\iiiind so $g \in \ext_P T_r$.

\iiiind Thus $\forall j:\closeopen{i+1,r+1}\ g \in \ext_P T_j$.

\iiind This shows that $\forall g\ (\B(d,f',g) \imp
\forall j:\closeopen{i+1,r+1}\ g \in \ext_P T_j)$.

\iiind Thus $P_{r+1}$ holds.

\iind This shows that $\forall r:\closeopen{i+1,i-1}\ (P_r \imp P_{r+1})$.

\iind Hence by induction $P_{i-1}$ holds,

\iind i.e.,
$\exists f\ (\B(d,e,f) \and \forall g\ (\B(d,f,g) \imp {\forall
j:\closeopen{i+1,i-1}\ g \in \ext_P T_j}))$.

\iind Hence by theorem~2.96(iii) $\exists f\ (\B(d,e,f) \and \forall g\
(\B(d,f,g) \imp g \in \ext_P C))$.

\ind This shows that $\forall^\#d,e\from P\ \exists f\ (\B(d,e,f) \and
\forall g\ (\B(d,f,g) \imp g \in \ext_P C))$.

This proves the theorem. \qed }

\theorem 2.99. For any pointed cell $C$ in a plane $P$, with vertices
$b_0,\ldots b_{n-1}$, and any $i,j,k,l:\Z_n$ such that $\wordered(i,k,j,l)$,
there is a point $d_{ij}^{kl}\from P$, with the properties

\item{(i)} $\forall i,j,k,l\ (\wordered(i,k,j,l) \imp b_ib_j
\meets_{d_{ij}^{kl}} b_kb_l)$

\item{(ii)} $\forall^{\ne} i,j,k\ d_{ij}^{ik}, d_{ij}^{ki}, d_{ji}^{ik},
d_{ji}^{ki} = b_i$

\item{(iii)} $\forall i,j,k,l\ (\wordered(i,k,j,l) \imp d_{ij}^{kl} =
d_{ij}^{lk} = d_{ji}^{kl} = d_{ji}^{lk} = d_{kl}^{ij})$

\item{(iv)} $\forall i,i',j,j',k,l,l'\ (\wordered(i,k,j,l) \and
\wordered(i',k,j',l') \and {k \ne i,j} \and l \ne l' \imp d_{ij}^{kl} \apart
d_{i'j'}^{kl'})$

\item{(v)} $\forall i,j,j',k,l,l'\ (\wordered(i,k,j,l) \and
\wordered(i,k,j',l') \and {k \ne i} \and j \ne j' \and {l \ne l'} \break \imp
{d_{ij}^{kl} \apart d_{ij'}^{kl'}})$

\item{(vi)} $\forall i,j,k,l\ (\ordered(i,k,j,l+1) \imp
\B(b_i,d_{ij}^{k,l+1},d_{ij}^{kl}))$

\item{(vii)} $\forall i,j,k,l\ (\wordered(i,k,j,l) \and i \ne k,l \imp
d_{ij}^{kl} \sim_{b_i} b_j)$

\item{(viii)} $\forall i,j,k,l\ (\wordered(i,k,j,l) \and k \ne i,j \imp
d_{ij}^{kl} \sim_{b_k} b_l)$

\item{(ix)} $\forall^{\ne} i,k,l\ \forall^{\ne} j,j'\
(\wordered(i,k,j,l) \and \wordered(i,k,j',l) \imp \newline \forall c\from\int_P
\tricell{b_i}{d_{ij}^{kl}}{d_{ij'}^{kl}}\ \, c \sim_{b_ib_k,P} b_l)$

\indentedlayout{

\proof

Consider any pointed cell $C$ in a plane $P$, with vertices $b_0,\ldots
b_{n-1}$.

\ind Consider any $i,j,k,l:\Z_n$ such that $\wordered(i,k,j,l)$.

\iind Then $i \ne j$ and $k \ne l$ and $\NOT\,(i=k \and j=l)$ and
$\NOT\,(i=l \and j=k)$.

\iind Thus $i \ne k \OR j \ne l$ and $i \ne l \OR j \ne k$,

\iind so $i \ne k,l \OR j \ne k,l \OR i,j \ne k \OR i,j \ne l$,

\iind so $b_i \out b_kb_l \OR b_j \out b_kb_l \OR b_k \out b_ib_j \OR b_l
\out b_ib_j$, so $b_ib_j \apart b_kb_l$.

\iind Also $i=k \OR i=l \OR j=k \OR j=l \OR \ordered(i,k,j,l) \OR
\ordered(i,l,j,k)$, where these disjuncts are mutually exclusive.

\iind If $i=k;l$ define $d_{ij}^{kl} \equiv b_i$.

\iind If $j=k;l$ define $d_{ij}^{kl} \equiv b_j$.

\iind If $\ordered(i,k,j,l) \OR \ordered(i,l,j,k)$, by theorem~2.82(iii) choose
$d_{ij}^{kl}$ such that $\B(b_i,d_{ij}^{kl},b_j)$ and $\B(b_k,d_{ij}^{kl},b_l)$.

\iind In all cases this gives $d_{ij}^{kl} \in b_ib_j, b_kb_l \liesin P$, so
$b_ib_j \meets_{d_{ij}^{kl}} b_kb_l$,

\iind and so $d_{ij}^{kl} = d_{ij}^{lk} = d_{ji}^{kl} = d_{ji}^{lk}
= d_{kl}^{ij}$.

\iind Suppose $i \ne k,l$.

\iiind If $j = k;l$ then $d_{ij}^{kl} \equiv b_j \apart b_i$, so $d_{ij}^{kl}
\sim_{b_i} b_j$.

\iiind If however $j \ne k,l$ then $\ordered(i,k,j,l) \OR \ordered(i,l,j,k)$,
so $\B(b_i,d_{ij}^{kl},b_j)$, so $d_{ij}^{kl} \sim_{b_i} b_j$.

\iiind Thus in either case $d_{ij}^{kl} \sim_{b_i} b_j$.

\iind This shows that $i \ne k,l \imp d_{ij}^{kl} \sim_{b_i} b_j$.

\ind Thus we have chosen $d_{ij}^{kl}\from P$ for all $i,j,k,l$ such that
$\wordered(i,k,j,l)$, satisfying (i,ii,iii,vii).

\ind Part~(viii) follows from parts~(vii,iii).

\medbreak

\ind (iv)

\ind Consider any $i,i',j,j',k,l,l':\Z_n$ such that $\wordered(i,k,j,l)$ and
$\wordered(i',k,j',l')$ and $k \ne i,j$ and $l \ne l'$.

\iind By our choice of $d_{ij}^{kl}$, either $d_{ij}^{kl} \equiv b_i;b_j$ or
$\B(b_k,d_{ij}^{kl},b_l)$;

\iind in any case $d_{ij}^{kl} \apart b_k$.

\iind By theorem~2.97(iii) $k \ne l,l'$,

\iind so $b_{l'} \out b_kb_l = b_kd_{ij}^{kl}$,

\iind so $d_{ij}^{kl} \out b_kb_{l'}$,

\iind but $d_{i'j'}^{kl'} \in b_kb_{l'}$,

\iind so $d_{ij}^{kl} \apart d_{i'j'}^{kl'}$.

\ind This shows that $\forall i,i',j,j',k,l,l'\ (\wordered(i,k,j,l) \and
\wordered(i',k,j',l') \and {k \ne i,j} \and l \ne l' \imp d_{ij}^{kl} \apart
d_{i'j'}^{kl'})$.

\medbreak

\ind (v)

\ind Consider any $i,j,j',k,l,l':\Z_n$ such that $\wordered(i,k,j,l)$ and
$\wordered(i,k,j',l')$ and $k \ne i$ and $j \ne j'$ and $l \ne l'$.

\iind Since $j \ne j'$ we have $k \ne j \OR k \ne j'$.

\iind In either case part~(iv) gives $d_{ij}^{kl} \apart d_{ij'}^{kl'}$.

\ind This shows that $\forall i,j,j',k,l,l'\ (\wordered(i,k,j,l) \and
\wordered(i,k,j',l') \and {k \ne i} \and j \ne j' \and l \ne l' \imp
{d_{ij}^{kl} \apart d_{ij'}^{kl'}})$.

\medbreak

\ind (vi)

\ind Consider any $i,j,k,l:\Z_n$ such that $\ordered(i,k,j,l+1)$.

\iind Then by theorem~2.81(ix) $\ordered(j,l+1,i,k)$,

\iind so $0 < (l+1)-j < i-j < k-j$,

\iind so $l-j < i-j < k-j$,

\iind so $\wordered(i,k,j,l)$.

\iind Also $k \ne i,j,l,l+1$.

\iind So $b_l \out b_kb_{l+1}$ and by part~(viii) $b_l \sim_{b_k} d_{ij}^{kl}$,

\iind so by theorem~2.17(vii) $b_l \sim_{b_kb_{l+1},P} d_{ij}^{kl}$.

\iind Since $0 < k-i < j-i < (l+1)-i$, we have $\wordered(i,k,j,l+1)$;

\iind and also $0 < k-i < j-i \le l-i < (l+1)-i$, so $\ordered(i,k,l,l+1)$.

\iind Hence $b_i \simapart_{b_kb_{l+1},P} b_l \sim_{b_kb_{l+1},P} d_{ij}^{kl}$.

\iind By part~(i), $b_ib_j \meets_{d_{ij}^{k,l+1}} b_kb_{l+1}$ and
$b_i,d_{ij}^{kl} \in b_ib_j$.

\iind Hence by theorem~2.17(xiii) $\B(b_i,d_{ij}^{k,l+1},d_{ij}^{kl})$.

\ind This shows that $\forall i,j,k,l\ (\ordered(i,k,j,l+1) \imp
\B(b_i,d_{ij}^{k,l+1},d_{ij}^{kl}))$.

\medbreak

\ind (ix)

\ind Consider any unequal $i,k,l:\Z_n$ and any unequal $j,j':\Z_n$ such that
$\wordered(i,k,j,l)$ and $\wordered(i,k,j',l)$.

\iind Then $d_{ij}^{kl}$ and $d_{ij'}^{kl}$ exist,

\iind and by part~(iii,iv) $d_{ij}^{kl} = d^{ij}_{kl} \apart d^{ij'}_{kl} =
d_{ij'}^{kl}$.

\iind Moreover $b_i \out b_kb_l = d_{ij}^{kl}d_{ij'}^{kl}$,

\iind so $\tricell{b_i}{d_{ij}^{kl}}{d_{ij'}^{kl}}$ is a triangular cell.

\iind Suppose $j,j' \ne k$.

\iiind By part~(viii) $d_{ij}^{kl} \sim_{b_k} b_l \sim_{b_k} d_{ij'}^{kl}$,

\iiind so since $b_l \out b_ib_k$ theorem~2.23(vii) gives
$d_{ij}^{kl} \sim_{b_ib_k,P} b_l \sim_{b_ib_k,P} d_{ij'}^{kl}$,

\iiind so by theorem~2.79(iv) $\forall c\from\int_P
\tricell{b_i}{d_{ij}^{kl}}{d_{ij'}^{kl}}\ \, c \sim_{b_ib_k,P} d_{ij}^{kl},
d_{ij'}^{kl},b_l$.

\iind This shows that $j,j' \ne k \imp \forall c\from\int_P
\tricell{b_i}{d_{ij}^{kl}}{d_{ij'}^{kl}}\ \, c \sim_{b_ib_k,P} b_l$.

\iind Suppose $j = k$.

\iiind Then $d_{ij}^{kl} = b_k$,

\iiind and, since $k = j \ne j'$, part~(viii) gives $d_{ij'}^{kl} \sim_{b_k}
b_l$,

\iiind so since $b_l \out b_ib_k$ theorem~2.23(vii) gives
$d_{ij'}^{kl} \sim_{b_ib_k,P} b_l$,

\iiind so $\forall c\from\int_P \tricell{b_i}{d_{ij}^{kl}}{d_{ij'}^{kl}}\ \, c
\sim_{b_ib_k,P} d_{ij'}^{kl} \sim_{b_ib_k,P} b_l$.

\iind This shows that $j=k \imp \forall c\from\int_P
\tricell{b_i}{d_{ij}^{kl}}{d_{ij'}^{kl}}\ \, c \sim_{b_ib_k,P} b_l$.

\iind Similarly $j'=k \imp \forall c\from\int_P
\tricell{b_i}{d_{ij}^{kl}}{d_{ij'}^{kl}}\ \, c \sim_{b_ib_k,P} b_l$.

\iind Thus in all three cases $\forall c\from\int_P
\tricell{b_i}{d_{ij}^{kl}}{d_{ij'}^{kl}}\ \, c \sim_{b_ib_k,P} b_l$.

\ind This shows that $\forall^{\ne} i,k,l\ \forall^{\ne} j,j'\
(\wordered(i,k,j,l) \and \wordered(i,k,j',l) \imp \forall c\from\int_P
\tricell{b_i}{d_{ij}^{kl}}{d_{ij'}^{kl}}\ c \sim_{b_ib_k,P} b_l)$.

This proves the theorem. \qed }

\theorem 2.100. For any pointed cell $C$, with vertices $b_0,\ldots b_{n-1}$,
and any unequal $i,k:\Z_n$, defining the triangular cells $T_j \equiv
\tricell{b_i}{b_j}{b_{j+1}}$ for all $j$ such that $i \ne j,j+1$, and triangular
cells $T'_l \equiv \tricell{b_k}{b_l}{b_{l+1}}$ for all $l$ such that $k \ne
l,l+1$, as in theorem~2.96, with points $d_{ij}^{kl}$ (abbreviated to $d_j^l$)
as in theorem~2.99,

\item{(i)} $\forall j,l\ (\ordered(i,k,j,l,l+1) \imp T_j \cap T'_l =
\quadcell{d_{j+1}^l}{d_j^l}{d_j^{l+1}}{d_{j+1}^{l+1}})$

\item{(ii)} $\forall j,l\ (\ordered(i,k,j,j+1) \and j=l \imp T_j \cap T'_l =
\tricell{b_j}{b_{j+1}}{d_j^{l+1}})$

\item{(iii)} $\forall j,l\ (\ordered(i,k,j,l) \and l+1=i \imp T_j \cap T'_l =
\tricell{b_i}{d_j^l}{d_{j+1}^l})$

\item{(iv)} $\forall j,l\ (\ordered(i,k,l) \and j=k \imp T_j \cap T'_l =
\tricell{b_k}{d_{j+1}^l}{d_{j+1}^{l+1}})$

\item{(v)} $\forall j,l\ (\ordered(i,l,j,j+1,k) \imp T_j \cap T'_l =
\quadcell{d_{j+1}^l}{d_j^l}{d_j^{l+1}}{d_{j+1}^{l+1}})$

\item{(vi)} $\forall j,l\ (\ordered(i,j,j+1,k) \and l=j \imp T_j \cap T'_l =
\tricell{b_j}{b_{j+1}}{d_{j+1}^l})$

\item{(vii)} $\forall j,l\ (\ordered(i,l+1,j+1,k) \and l=i \imp T_j \cap T'_l =
\tricell{b_i}{d_j^{l+1}}{d_{j+1}^{l+1}})$

\item{(viii)} $\forall j,l\ (\ordered(i,l+1,k) \and j+1=k \imp T_j \cap T'_l =
\tricell{b_k}{d_j^l}{d_j^{l+1}})$

\indentedlayout{

\proof

Consider any pointed cell $C$ in a plane $P$, with vertices $b_0,\ldots
b_{n-1}$, and any unequal $i,k:\Z_n$, and triangular cells as above.

\ind First we prove the following proposition.

\ind Consider any unequal $i,j,k$ and any points $d,e,f$ such that $d
\sim_{b_i} b_k$ and $e \apart f$ and $e,f \in b_ib_j$.

\iind Since $b_k \out b_ib_j$ theorem~2.23(vii) gives $d \sim_{b_ib_j,P} b_k$,

\iind but $b_ib_j = ef$,

\iind so $\forall c\ (c \sim_{ef,P} d \iff c \sim_{b_ib_j,P} d \iff c
\sim_{b_ib_j,P} b_k)$.

\ind This shows that $\forall^{\ne} i,j,k\ \forall d,e,f\ (d \sim_{b_i} b_k \and
e \apart f \and e,f \in b_ib_j \imp \forall c\ (c \sim_{ef,P} d \iff c
\sim_{b_ib_j,P} b_k))$.~($*$)

\ind (i)

\ind Suppose $\ordered(i,k,j,l,l+1)$.

\iind First we show that
$\quadcell{d_{j+1}^l}{d_j^l}{d_j^{l+1}}{d_{j+1}^{l+1}}$ is a quadrilateral cell.

\iind Now $0 < l-j < (l+1)-j < i-j < k-j$,

\iind so $\wordered(i,k,j,l)$ and $\wordered(i,k,j,l+1)$,

\iind and $l-(j+1) < (l+1)-(j+1) < i-(j+1) < k-(j+1)$,

\iind so $\wordered(i,k,j+1,l)$ and $\wordered(i,k,j+1,l+1)$.

\iind Thus the points $d_j^l,d_j^{l+1},d_{j+1}^l,d_{j+1}^{l+1}$ exist.

\iind Note that $i,k \ne j,j+1,l,l+1$.

\iind Since $k \ne i,j$ theorem~2.99(iv) gives $d_j^l \apart d_j^{l+1}$.

\iind Since $i \ne k,l$ theorem~2.99(iii.iv) give $d_j^l \apart d_{j+1}^l$.

\iind Since $k \ne i,j+1$ theorem~2.99(iv) gives $d_{j+1}^l \apart
d_{j+1}^{l+1}$.

\iind Since $i \ne k,l+1$ theorem~2.99(iii,iv) give $d_j^{l+1} \apart
d_{j+1}^{l+1}$.

\iind Since $k \ne i$ theorem~2.99(v) gives $d_j^l \apart d_{j+1}^{l+1}$ and
$d_j^{l+1} \apart d_{j+1}^l$.

\iind Thus $\apart\!(d_{j+1}^l, d_j^l, d_j^{l+1}, d_{j+1}^{l+1})$.

\iind Since $i \ne k,l,l+1$ theorem~2.99(vii) gives $d_{j+1}^l \sim_{b_i}
b_{j+1} \sim_{b_i} d_{j+1}^{l+1}$,

\iind so since $b_{j+1} \out b_ib_j$ theorem~2.23(vii) gives
$d_{j+1}^l \sim_{b_ib_j,P} b_{j+1} \sim_{b_ib_j,P} d_{j+1}^{l+1}$.

\iind But $b_ib_j = d_j^ld_j^{l+1}$, so
$d_{j+1}^l \sim_{d_j^ld_j^{l+1},P} d_{j+1}^{l+1}$.

\iind Similarly
$d_j^l \sim_{d_j^{l+1}d_{j+1}^{l+1},P} d_{j+1}^l$ and $d_j^l
\sim_{d_{j+1}^{l+1}d_{j+1}^l,P} d_j^{l+1}$ and $d_j^{l+1}
\sim_{d_{j+1}^ld_j^l,P} d_{j+1}^{l+1}$.

\iind Thus $\quadcell{d_{j+1}^l}{d_j^l}{d_j^{l+1}}{d_{j+1}^{l+1}}$ is a
quadrilateral cell.

\iind Since $i \ne k,l$ theorem~2.99(vii) gives $d_{j+1}^l \sim_{b_i}
b_{j+1}$ and $d_j^l \sim_{b_i} b_j$,

\iind so ($*$) gives $\forall c\ (c \sim_{d_j^ld_j^{l+1},P} d_{j+1}^l \iff
c \sim_{b_ib_j,P} b_{j+1})$~(1)

\iind and $\forall c\ (c \sim_{d_{j+1}^{l+1}d_{j+1}^l,P} d_j^l \iff
c \sim_{b_ib_{j+1},P} b_j)$.~(2)

\iind Consider any point $c \from \int_P
\quadcell{d_{j+1}^l}{d_j^l}{d_j^{l+1}}{d_{j+1}^{l+1}}$.

\iiind Since $c \sim_{d_j^ld_j^{l+1},P} d_{j+1}^l$, (1) gives $c
\sim_{b_ib_j,P} b_{j+1}$.

\iiind Since $c \sim_{d_{j+1}^{l+1}d_{j+1}^l,P} d_j^l$, (2) gives $c
\sim_{b_ib_{j+1},P} b_j$.

\iiind Since $j \ne k,l,l+1$ and $j+1 \ne k,l+1$, theorem~2.99(vii) gives
$d_j^l,d_j^{l+1} \sim_{b_j} b_i$ and $d_{j+1}^{l+1} \sim_{b_{j+1}} b_i$,

\iiind so since $b_i \out b_jb_{j+1}$ theorem~2.23(vii) gives $d_j^l, d_j^{l+1}
\sim_{b_jb_{j+1},P} b_i \sim_{b_jb_{j+1},P} d_{j+1}^{l+1}$.

\iiind Suppose $j+1 = l$.

\iiiind Then $d_{j+1}^l = b_{j+1} \in b_jb_{j+1}$,

\iiiind so since $c \in \int_P
\quadcell{d_{j+1}^l}{d_j^l}{d_j^{l+1}}{d_{j+1}^{l+1}}$ theorem~2.80(iv) gives
$c \sim_{b_jb_{j+1},P} b_i$.

\iiind This shows that $j+1 = l \imp c \sim_{b_jb_{j+1},P} b_i$.

\iiind Suppose $j+1 \ne l$.

\iiiind By theorem~2.99(vii) $d_{j+1}^l \sim_{b_{j+1}} b_i$,

\iiiind so since $b_i \out b_jb_{j+1}$ theorem~2.23(vii) gives
$d_{j+1}^l \sim_{b_jb_{j+1},P} b_i \sim_{b_jb_{j+1},P} d_j^l, d_j^{l+1},
d_{j+1}^{l+1}$,

\iiiind so since $c \in \int_P
\quadcell{d_{j+1}^l}{d_j^l}{d_j^{l+1}}{d_{j+1}^{l+1}}$
theorem~2.80(v) gives $c \sim_{b_jb_{j+1},P} b_i$.

\iiind This shows that $j+1 \ne l \imp c \sim_{b_jb_{j+1},P} b_i$.

\iiind In either case, $c \sim_{b_jb_{j+1},P} b_i$.

\iiind Thus $c \in \int_P T_j$.

\iiind Similarly (swapping $i,j,j+1 \leftrightarrow k,l+1,l$) $c \in \int_P
T'_l$.

\iiind Thus $c \in \int_P T_j \cap T'_l$.

\iind This shows that $\quadcell{d_{j+1}^l}{d_j^l}{d_j^{l+1}}{d_{j+1}^{l+1}}
\subseteq T_j \cap T'_l$.

\iind Consider any point $c \in \int_P T_j \cap T'_l$.

\iiind Then $c \in \int_P T_j$ and $c \in \int_P T'_l$.

\iiind Since $c \sim_{b_ib_j,P} b_{j+1}$, (1) gives
$c \sim_{d_j^ld_j^{l+1},P} d_{j+1}^l \sim_{d_j^ld_j^{l+1},P} d_{j+1}^{l+1}$.

\iiind Since $c \sim_{b_ib_{j+1},P} b_j$, (2) gives
$c \sim_{d_{j+1}^{l+1}d_{j+1}^l,P} d_j^l$.

\iiind Similarly (swapping $i,j,j+1 \leftrightarrow k,l+1,l$)
$c \sim_{d_j^{l+1}d_{j+1}^{l+1},P} d_{j+1}^l$ and $c \sim_{d_{j+1}^ld_j^l,P}
d_{j+1}^{l+1} \sim_{d_{j+1}^ld_j^l,P} d_j^{l+1}$.

\iiind Thus $c \in \int_P
\quadcell{d_{j+1}^l}{d_j^l}{d_j^{l+1}}{d_{j+1}^{l+1}}$.

\iind This shows that $T_j \cap T'_l \subseteq
\quadcell{d_{j+1}^l}{d_j^l}{d_j^{l+1}}{d_{j+1}^{l+1}}$.

\iind Thus $T_j \cap T'_l =
\quadcell{d_{j+1}^l}{d_j^l}{d_j^{l+1}}{d_{j+1}^{l+1}}$.

\ind This shows that
$\forall j,l\ (\ordered(i,k,j,l,l+1) \imp T_j \cap T'_l =
\quadcell{d_{j+1}^l}{d_j^l}{d_j^{l+1}}{d_{j+1}^{l+1}})$.

\medbreak

\ind (ii)

\ind Consider any $j,l:\Z_n$ such that $\ordered(i,k,j,j+1)$ and $j=l$.

\iind Then $i \ne j,j+1$ and $k \ne l,l+1$,

\iind and $k-i < j-i < (l+1)-i$,
so $\wordered(i,k,j,l+1)$, so $d_j^{l+1}$ exists.

\iind Also $j \ne k,l+1$, so by theorem~2.99(vii) $d_j^{l+1} \apart b_j$,

\iind so $b_{j+1} \out b_ib_j = d_j^{l+1}b_j$,

\iind so $\tricell{b_j}{b_{j+1}}{d_j^{l+1}}$ is a triangular cell.

\iind Consider any point $c \from \int_P \tricell{b_j}{b_{j+1}}{d_j^{l+1}}$.

\iiind Since $i \ne k,l+1$ theorem~2.99(vii) gives $d_j^{l+1}
\sim_{b_i} b_j$,

\iiind so $b_id_j^{l+1} = b_ib_j$,

\iiind so, since $c \sim_{b_jd_j^{l+1},P} b_{j+1}$, this gives
$c \sim_{b_ib_j,P} b_{j+1}$.

\iiind Since $j \ne k,l+1$ theorem~2.99(vii) gives
$d_j^{l+1} \sim_{b_j} b_i$,

\iiind so, since $c \sim_{b_jb_{j+1},P} d_j^{l+1}$, ($*$) gives
$c \sim_{b_jb_{j+1},P} b_i$.

\iiind Now $d_{j+1,j}^{ij} = b_j$ and $d_{j+1,k}^{ij} = d_j^{j+1} =
d_j^{l+1}$ and $\ne\!(j+1,i,j)$ and $j \ne k$,

\iiind so since $c \in \int_P \tricell{b_j}{b_{j+1}}{d_j^{l+1}}$,
theorem~2.99(ix) gives $c \sim_{b_{j+1}b_i,P} b_j$.

\iiind Thus $c \in \int_P T_j$.

\iiind Similarly (swapping $i,j,j+1 \leftrightarrow k,l+1,l$) $c \in \int_P
T'_l$.

\iiind Thus $c \in \int_P\, T_j \cap T'_l$.

\iind This shows that $\tricell{b_j}{b_{j+1}}{d_j^{l+1}} \subseteq T_j \cap
T'_l$.

\iind Conversely consider any point $c \from \int_P\, T_j \cap T'_l$.

\iiind Then $c \in \int_P T_j$ and $c \in \int_P T'_l$.

\iiind Thus $c \sim_{b_jb_{j+1},P} b_i$.

\iiind By theorem~2.99(vii) $b_i \sim_{b_j} d_j^{l+1}$,

\iiind so since $b_i \out b_jb_{j+1}$ theorem~2.23(vii) gives $b_i
\sim_{b_jb_{j+1},P} d_j^{l+1}$.

\iiind Thus $c \sim_{b_jb_{j+1},P} b_i \sim_{b_jb_{j+1},P} d_j^{l+1}$.

\iiind Also $c \sim_{b_ib_j,P} b_{j+1}$,

\iiind but $b_ib_j = d_j^{l+1}b_j$, so $c \sim_{d_j^{l+1}b_j,P} b_{j+1}$.

\iiind Also $c \sim_{b_kb_{l+1},P} b_l$,

\iiind but $b_kb_{l+1} = d_j^{l+1}b_{j+1}$, so $c \sim_{d_j^{l+1}b_{j+1},P}
b_l = b_j$.

\iiind Thus $c \in \int_P \tricell{b_j}{b_{j+1}}{d_j^{l+1}}$.

\iind This shows that $T_j \cap T'_l \subseteq
\tricell{b_j}{b_{j+1}}{d_j^{l+1}}$.

\ind This shows that $\forall j,l\ (\ordered(i,k,j,j+1) \and j=l \imp T_j \cap
T'_l = \tricell{b_j}{b_{j+1}}{d_j^{l+1}})$.

\medbreak

\ind (iii)

\ind Consider any $j,l:\Z_n$ such that $\ordered(i,k,j,l)$ and $l+1=i$.

\iind Then $\ordered(j,l,i,k)$,

\iind so $0 < l-j < i-j < k-j$,

\iind so $l-(j+1) < i-(j+1) < k-(j+1)$,

\iind so $\wordered(i,k,j,l)$ and $\wordered(i,k,j+1,l)$,

\iind so $d_j^l,d_{j+1}^l$ exist.

\iind Note that $i \ne j,j+1$ and $k \ne l,l+1$.

\iind Since $i \ne k,l$ theorem~2.99(iii,iv) give $d_j^l = d_{kl}^{ij} \apart
d_{kl}^{i,j+1} = d_{j+1}^l$,

\iind so $b_i \out b_kb_l = d_j^ld_{j+1}^l$,

\iind so $\tricell{b_i}{d_j^l}{d_{j+1}^l}$ is a triangular cell.

\iind Since $i \ne k,l$ theorem~2.99(vii) gives $d_{j+1}^l \sim_{b_i}
b_{j+1}$ and $d_j^l \sim_{b_i} b_j$,

\iind so ($*$) gives $\forall c\ (c \sim_{d_j^lb_i,P} d_{j+1}^l \iff
c \sim_{b_ib_j,P} b_{j+1})$~(3)

\iind and $\forall c\ (c \sim_{d_{j+1}^lb_i,P} d_j^l \iff
c \sim_{b_ib_{j+1},P} b_j)$.~(4)

\iind Consider any point $c \from \int_P \tricell{b_i}{d_j^l}{d_{j+1}^l}$.

\iiind Since $c \sim_{d_j^lb_i,P} d_{j+1}^l$, (3) gives
$c \sim_{b_ib_j,P} b_{j+1}$.

\iiind Since $c \sim_{d_{j+1}^lb_i,P} d_j^l$, (4) gives $c \sim_{b_ib_{j+1},P}
b_j$.

\iiind Suppose $l = j+1$.

\iiiind Then $d_{j+1}^l = b_{j+1}$ and $b_i = d_{li}^{ji}$ and $d_j^l \equiv
d_{ij}^{kl} = d_{lk}^{ji}$ and $\ne\!(j+1,j,i)$ and $i \ne k$,

\iiiind so since $c \in \int_P \tricell{b_i}{d_j^l}{d_{j+1}^l}$
theorem~2.99(ix) gives $c \sim_{b_jb_{j+1},P} b_i$.

\iiind This shows that $l = j+1 \imp c \sim_{b_jb_{j+1},P} b_i$.

\iiind Suppose $l \ne j+1$.

\iiiind Since $j,j+1 \ne k,l$ theorem~2.99(vii) gives $d_j^l \sim_{b_j} b_i$
and $d_{j+1}^l \sim_{b_{j+1}} b_i$,

\iiiind so since $b_i \out b_jb_{j+1}$ theorem~2.23(vii) gives $d_j^l
\sim_{b_jb_{j+1},P} b_i \sim_{b_jb_{j+1},P} d_{j+1}^l$,

\iiiind so since $c \in \int_P \tricell{b_i}{d_j^l}{d_{j+1}^l}$
theorem~2.79(vi) gives $c \sim_{b_jb_{j+1},P} b_i$.

\iiind This shows that $l \ne j+1 \imp c \sim_{b_jb_{j+1},P} b_i$.

\iiind In either case, $c \sim_{b_jb_{j+1},P} b_i$.

\iiind Thus $c \in \int_P T_j$.

\iiind Moreover, $c \sim_{d_j^ld_{j+1}^l,P} b_i$,

\iiind but $d_j^ld_{j+1}^l = b_kb_l$, so $c \sim_{b_kb_l,P} b_i \equiv b_{l+1}$.

\iiind Also $\ne\!(i,k,l)$ and $j \ne j+1$,

\iiind so since $c \in \int_P \tricell{b_i}{d_j^l}{d_{j+1}^l}$
theorem~2.99(ix) gives $c \sim_{b_{l+1}b_k,P} b_l$,

\iiind and $c \sim_{b_{l+1}b_l,P} b_k$.

\iiind Thus $c \in \int_P T'_l$.

\iiind Thus $c \in \int_P\, T_j \cap T'_l$.

\iind This shows that $\tricell{b_i}{d_j^l}{d_{j+1}^l} \subseteq T_j \cap
T'_l$.

\iind Conversely consider any point $c \from \int_P\, T_j \cap T'_l$.

\iiind Then $c \in \int_P T_j$ and $c \in \int_P T'_l$,

\iiind so, by (3) and (4), $c \sim_{d_j^lb_i,P} d_{j+1}^l$ and $c
\sim_{d_{j+1}^lb_i,P} d_j^l$.

\iiind Since $c \sim_{b_kb_l} b_{l+1}$ and $d_j^ld_{j+1}^l = b_kb_l$,
we have $c \sim_{d_j^ld_{j+1}^l,P} b_{l+1} \equiv b_i$.

\iiind Thus $c \in \int_P \tricell{b_i}{d_j^l}{d_{j+1}^l}$.

\iind This shows that $T_j \cap T'_l \subseteq \tricell{b_i}{d_j^l}{d_{j+1}^l}$.

\ind This shows that $\forall j,l\ (\ordered(i,k,j,l) \and l+1=i \imp T_j \cap
T'_l = \tricell{b_i}{d_j^l}{d_{j+1}^l})$.

\medbreak

\ind (iv)

\ind Consider any $j,l:\Z_n$ such that $\ordered(i,k,l)$ and $j=k$.

\iind Then $\ordered(j,l,i)$, so $0 < l-j < i-j$,

\iind so $l-(j+1) < i-(j+1) < n-1 = k-(j+1)$,

\iind so $\wordered(i,k,j+1,l)$.

\iind Also $\ordered(l,i,k)$, so $0 < i-l < k-l$,

\iind so $i-(l+1) < k-(l+1) < k-l = (j+1)-(l+1)$,

\iind so $\wordered(i,k,j+1,l+1)$.

\iind Thus $d_{j+1}^l, d_{j+1}^{l+1}$ exist.

\iind Note that $i \ne j,j+1$ and $k \ne l,l+1$.

\iind Since $k \ne i,j+1$ theorem~2.99(iv) gives $d_{j+1}^l \apart
d_{j+1}^{l+1}$,

\iind so $b_k \out b_ib_{j+1} = d_{j+1}^ld_{j+1}^{l+1}$,

\iind so $\tricell{b_k}{d_{j+1}^l}{d_{j+1}^{l+1}}$ is a triangular cell.

\iind Since $k \ne i,j+1$ theorem~2.99(viii) gives $d_{j+1}^{l+1} \sim_{b_k}
b_{l+1}$ and $d_{j+1}^l \sim_{b_k} b_l$,

\iind so ($*$) gives $\forall c\ (c \sim_{b_kd_{j+1}^l,P} d_{j+1}^{l+1} \iff c
\sim_{b_kb_l,P} b_{l+1})$~(5)

\iind and $\forall c\ (c \sim_{b_kd_{j+1}^{l+1},P} d_{j+1}^l \iff c
\sim_{b_kb_{l+1},P} b_l)$.~(6)

\iind Consider any point $c \from \int_P
\tricell{b_k}{d_{j+1}^l}{d_{j+1}^{l+1}}$.

\iiind Now $\ne\!\!(k,i,j+1)$ and $l \ne l+1$,

\iiind so since $c \in \int_P \tricell{b_k}{d_{j+1}^l}{d_{j+1}^{l+1}}$
theorem~2.99(ix) gives $c \sim_{b_ib_j,P} b_{j+1}$

\iiind and $c \sim_{b_jb_{j+1},P} b_i$.

\iiind We have $b_ib_{j+1} = d_{j+1}^ld_{j+1}^{l+1}$ and $b_k \equiv b_j$,

\iiind so, since $c \sim_{d_{j+1}^ld_{j+1}^{l+1},P} b_k$,
this gives gives $c \sim_{b_ib_{j+1},P} b_j$.

\iiind Since $c \sim_{b_kd_{j+1}^l,P} d_{j+1}^{l+1}$, (5) gives $c
\sim_{b_kb_l,P} b_{l+1}$.

\iiind Since $c \sim_{b_kd_{j+1}^{l+1},P} d_{j+1}^l$, (6) gives $c
\sim_{b_kb_{l+1},P} b_l$.

\iiind Suppose $l = j+1$.

\iiiind Then $\ne\!(l,l+1,k)$ and $i \ne j$ and $d_{j+1}^l = b_l$ and
$d_{j+1}^{l+1} = d_{li}^{l+1,k}$ and $b_k = d_{lj}^{l+1,k}$,

\iiiind so since $c \in \int_P \tricell{b_k}{d_{j+1}^l}{d_{j+1}^{l+1}}$
theorem~2.99(ix) gives $c \sim_{b_lb_{l+1},P} b_k$.

\iiind This shows that $l = j+1 \imp c \sim_{b_lb_{l+1},P} b_k$.

\iiind Suppose $l+1 = i$.

\iiiind Now $\ne\!(i,k,l)$ and $j \ne j+1$ and $b_k \equiv b_j = d_j^l$ and
$d_{j+1}^{l+1} = b_i$,

\iiiind so since $c \in \int_P \tricell{b_k}{d_{j+1}^l}{d_{j+1}^{l+1}}$
theorem~2.99(ix) gives $c \sim_{b_lb_{l+1},P} b_k$.

\iiind This shows that $l+1 = i \imp c \sim_{b_lb_{l+1},P} b_k$.

\iiind Suppose $l \ne j+1$ and $l+1 \ne i$.

\iiiind Since $l,l+1 \ne i,j+1$ theorem~2.99(vii) gives
$d_{j+1}^l \sim_{b_l} b_k \sim_{b_{l+1}} d_{j+1}^{l+1}$,

\iiiind and $b_k \out b_lb_{l+1}$, so by theorem~2.23(vii)
$d_{j+1}^l \sim_{b_lb_{l+1},P} b_k \sim_{b_lb_{l+1},P} d_{j+1}^{l+1}$,

\iiiind so since $c \in \int_P \tricell{b_k}{d_{j+1}^l}{d_{j+1}^{l+1}}$
theorem~2.79(vi) gives $c \sim_{b_lb_{l+1},P} b_k$.

\iiind This shows that $l \ne j+1 \and l+1 \ne i \imp c \sim_{b_lb_{l+1},P}
b_k$.

\iiind Thus in all three cases $c \sim_{b_lb_{l+1},P} b_k$.

\iiind Thus $c \in \int_P\, T_j \cap T'_l$.

\iind This shows that $\tricell{b_k}{d_{j+1}^l}{d_{j+1}^{l+1}} \subseteq
T_j \cap T'_l$.

\iind Conversely consider any point $c \from \int_P\, T_j \cap T'_l$.

\iiind Then $c \in \int_P T_j$ and $c \in \int_P T'_l$.

\iiind We have $b_ib_{j+1} = d_{j+1}^ld_{j+1}^{l+1}$ and $b_j \equiv b_k$,

\iiind so, since $c \sim_{b_ib_{j+1},P} b_j$, this gives
$c \sim_{d_{j+1}^ld_{j+1}^{l+1},P} b_k$.

\iiind Since $c \sim_{b_kb_l,P} b_{l+1}$, (5) gives $c \sim_{b_kd_{j+1}^l,P}
d_{j+1}^{l+1}$.

\iiind Since $c \sim_{b_kb_{l+1},P} b_l$, (6) gives $c
\sim_{b_kd_{j+1}^{l+1},P} d_{j+1}^l$.

\iiind Thus $c \in \int_P \tricell{b_k}{d_{j+1}^l}{d_{j+1}^{l+1}}$.

\iind This shows that $T_j \cap T'_l \subseteq
\tricell{b_k}{d_{j+1}^l}{d_{j+1}^{l+1}}$.

\ind This shows that $\forall j,l\ (\ordered(i,k,l) \and j=k \imp
T_j \cap T'_l = \tricell{b_k}{d_{j+1}^l}{d_{j+1}^{l+1}})$.

\medbreak

\ind (v--viii) are just like (i--iv), respectively, with the order
$<$ reversed and swapping $j \leftrightarrow j+1$ and $l \leftrightarrow l+1$.

\ind In the case of part~(v), the condition $\ordered(i,l,j,j+1,k)$ needs to be
transformed a little. Reversing the order and swapping turns it into
$\ordered(k,j,j+1,l+1,i)$.

\ind Cyclically permuting this by theorem~2.81(ix) gives
$\ordered(i,k,j,j+1,l+1)$.

\ind This means $0 < k-i < j-i < j+1-i < l+1-i$,

\ind which by theorem~2.81(v) is equivalent to $0 < k-i < j-i < j+1-i \le l-i <
l+1-i$, and hence to $0 < k-i < j-i < l-i < l+1-i$,

\ind which is $\ordered(i,k,j,l,l+1)$, the condition in part~(i).

This proves the theorem. \qed }

\theorem 2.101. Consider any pointed cell $C$, with vertices
$b_0,\ldots \allowbreak b_{n-1}$, in a plane $P$. For any $i,j:\Z_n$ with $i \ne
j-1,j,j+1$, define a pointed cell $C_1$ with vertices $b_i,b_{i+1},\ldots b_j$
and a pointed cell $C_2$ with vertices $b_j,b_{j+1},\ldots b_i$. Then

\item{(i)} $C_1$ and $C_2$ are pointed cells, as claimed,

\item{(ii)} $(C) = (C_1,C_2)$ (as polygons),

\item{(iii)} $C_1 = C \cap (X_1)$ and $C_2 = C \cap (X_2)$, where the halfplane
$X_1 \equiv (b_ib_j,b_{i+1})$ and $X_2 \equiv (b_ib_j,b_{j+1})$,

\item{(iv)} $b_{i+1} \simapart_{b_ib_j,P} b_{j+1}$ and $\disj(C_1,C_2)$.

\indentedlayout{

\proof

Consider any such cell $C$ and $i,j:\Z_n$ and pointed cells $C_1,C_2$, as
defined.

\ind (i)

\ind Theorem~2.83(iii) tells us that $b_i,b_{i+1},\ldots b_j$ and
$b_j,b_{j+1},\ldots b_i$ define pointed cells.

\medbreak

\ind (ii)

\ind By theorem~2.96(ii) $(C) = (T_{i+1},T_{i+2}, \ldots T_{i-2})$, where,
for each $k:\closeopen{i+1,i-1}$, $T_k \equiv \tricell{b_i}{b_k}{b_{k+1}}$.

\ind Similarly $(C_1) = (T_{i+1},T_{i+2},\ldots T_{j-1})$ and $(C_2) =
(T_j,T_{j+1},\ldots T_{i-2})$.

\ind Thus $(C) = (T_{i+1},T_{i+2}, \ldots T_{i-2})
\equiv (T_{i+1},T_{i+2},\ldots T_{j-1}) \cup (T_j,T_{j+1},\ldots T_{i-2})
= (C_1) \cup (C_2) \equiv (C_1,C_2)$.

\medbreak

\ind (iii)

\ind By part~(ii) and theorem~2.87(iii) $(C_1) \subseteq (C)$ and $(C_2)
\subseteq (C)$ (as polygons),

\ind and so by theorem~2.85(xiii) $C_1 \subseteq C$ and $C_2 \subseteq C$ (as
cells).

\ind $X_1$ is one of the halfplanes in $C_1$, so $C_1 \subseteq (X_1)$.

\ind $X_2$ is one of the halfplanes in $C_2$, so $C_2 \subseteq (X_2)$.

\ind Thus $C_1 \subseteq C \cap (X_1)$ and $C_2 \subseteq C \cap (X_2)$.

\ind Conversely
$$\eqqalign{}{
C \cap (X_1)
&\equiv ((b_0b_1,b_2),(b_1b_2,b_3), \ldots (b_{n-1}b_0,b_1), X_1) &\cr
&\subseteq ((b_ib_{i+1},b_{i+2}), (b_{i+1}b_{i+2},b_{i+3}), \ldots
(b_{j-1}b_j,b_{j+1}), X_1) &\cr
&= ((b_ib_{i+1},b_{i+2}), (b_{i+1}b_{i+2},b_{i+3}), \ldots
(b_{j-1}b_j,b_i), (b_ib_j,b_{i+1}))
&\cr&
&\kern-40pt\text{since $b_{j+1} \sim_{b_{j-1}b_j,P} b_i$}\cr
&\equiv C_1 &\cr
}$$

\ind and similarly
$$\eqqalign{}{
C \cap (X_2)
&\equiv ((b_0b_1,b_2),(b_1b_2,b_3), \ldots (b_{n-1}b_0,b_1), X_2) &\cr
&\subseteq ((b_jb_{j+1},b_{j+2}), (b_{j+1}b_{j+2},b_{j+3}), \ldots
(b_{i-1}b_i,b_{i+1}), X_2) &\cr
&= ((b_jb_{j+1},b_{j+2}), (b_{j+1}b_{j+2},b_{j+3}), \ldots
(b_{i-1}b_i,b_j), (b_ib_j,b_{j+1}))
&\cr&
&\kern-40pt\text{since $b_{i+1} \sim_{b_{i-1}b_i,P} b_j$}\cr
&\equiv C_2. &\cr
}$$

\ind Thus $C_1 = C \cap (X_1)$ and $C_2 = C \cap (X_2)$.

\medbreak

\ind (iv)

\ind Since $j-i \ne -1,0,1$ theorem~2.81(vi) gives $0 < 1 < j-i < j+1-i$,

\ind i.e., $\ordered(i,i+1,j,j+1)$,

\ind so $b_{i+1} \simapart_{b_ib_j,P} b_{j+1}$,

\ind so $X_2 \equiv \compl{X_1}$,

\ind so $\disj((X_1),(X_2))$,

\ind so, by part~(iii) and theorem~2.88(ii), $\disj(C_1,C_2)$.

This proves the theorem. \qed }

\theorem 2.102. Consider any pointed cell $C$, with vertices
$b_0,\ldots \allowbreak b_{n-1}$. For any $i,j:\Z_n$ with $i \ne j,j+1$, and any
point $c$ such that $\B(b_j,c,b_{j+1})$, define a pointed cell $C_1$ with
vertices $c,b_i,b_{i+1},\ldots b_j$ and a pointed cell $C_2$ with vertices
$c,b_{j+1},\ldots b_i$. Then

\item{(i)} $C_1$ and $C_2$ are pointed cells, as claimed,

\item{(ii)} $(C) = (C_1,C_2)$ (as polygons),

\item{(iii)} $C_1 = C \cap (X_1)$ and $C_2 = C \cap (X_2)$, where the halfplane
$X_1 \equiv (b_ic,b_{i+1})$ and $X_2 \equiv (b_ic,b_{j+1})$,

\item{(iv)} $b_{i+1} \simapart_{b_ic,b_{i+1},P} b_{j+1}$ and $\disj(C_1,C_2)$.

\indentedlayout{

\proof

Consider any such cell $C$ (in a plane $P$) and $i,j:\Z_n$ and a point $c$ and
pointed cells $C_1,C_2$, as stated.

\ind (i)

\ind By theorem~2.83(iii) $b_i,b_{i+1},\ldots b_{j+1}$ define a pointed cell,

\ind and hence by theorem~2.83(ii) so do $b_{j+1}, b_j, \ldots b_{i+1},b_i$,

\ind and hence by theorem~2.83(iv) so do $c,b_j,\ldots b_{i+1},b_i$,

\ind and hence by theorem~2.83(ii) so do $b_i, b_{i+1}, \ldots b_j,c$,

\ind and hence by theorem~2.83(i) so do $c,b_i, b_{i+1}, \ldots b_j$, as
required.

\ind Also, by theorem~2.83(iii), $b_j,b_{j+1},\ldots b_i$ define a pointed
cell,

\ind and hence by theorem~2.83(iv) so do $c,b_{j+1},\ldots b_i$, as
required.

\medbreak

\ind (ii)

\ind For each $k:\closeopen{i+1,i-1}$, define
$T_k \equiv \tricell{b_i}{b_k}{b_{k+1}}$.

\ind Then
$$\eqqalign{\hskip-13pt}{
&(C_1,C_2)
\equiv (C_1) \cup (C_2) &\cr
&= (T_{i+1},T_{i+2},\ldots T_{j-1},\tricell{b_i}{b_j}c) \cup
(\tricell{b_i}c{b_{j+1}},T_{j+1},\ldots T_{i-2})
&\text{by theorem~2.96(ii)} \cr
&\equiv (T_{i+1},T_{i+2},\ldots T_{j-1}) \cup
(\tricell{b_i}{b_j}c, \tricell{b_i}c{b_{j+1}}) \cup (T_{j+1},\ldots T_{i-2})
&\cr
&= (T_{i+1},T_{i+2},\ldots T_{j-1}) \cup (T_j) \cup (T_{j+1},\ldots T_{i-2})
&\text{by theorem~2.93(i)} \cr
&\equiv (T_{i+1},T_{i+2},\ldots T_{j-1},T_j,T_{j+1},\ldots T_{i-2}) &\cr
&= (C) &\text{by theorem~2.96(ii).} \cr
}$$

\medbreak

\ind (iii)

\ind By part~(ii) and theorem~2.87(iii) $(C_1) \subseteq (C)$ and $(C_2)
\subseteq (C)$ (as polygons),

\ind and so by theorem~2.85(xiii) $C_1 \subseteq C$ and $C_2 \subseteq C$ (as
cells).

\ind $X_1$ is one of the halfplanes in $C_1$, so $C_1 \subseteq (X_1)$.

\ind $X_2$ is one of the halfplanes in $C_2$, so $C_2 \subseteq (X_2)$.

\ind Thus $C_1 \subseteq C \cap (X_1)$ and $C_2 \subseteq C \cap (X_2)$.

\ind For the converse, by theorem~2.17(vii) $b_{j+1} \sim_{b_{j-1}b_j,P} c$,

\ind so $(b_{j-1}b_j,b_{j+1}) = (b_{j-1}b_j,c)$ (as halfplanes);

\ind and $b_jb_{j+1} = b_jc$ and $b_{j+2} \sim_{b_jb_{j+1},P} b_i$,
so $(b_jb_{j+1},b_{j+2}) = (b_jc,b_i)$;

\ind so
$$\eqqalign{}{
C \cap (X_1)
&\equiv ((b_0b_1,b_2),(b_1b_2,b_3), \ldots (b_{n-1}b_0,b_1), X_1) &\cr
&\subseteq ((b_ib_{i+1},b_{i+2}), (b_{i+1}b_{i+2},b_{i+3}), \ldots
(b_{j-1}b_j,b_{j+1}), (b_jb_{j+1},b_{j+2}), X_1) &\cr
&= ((b_ib_{i+1},b_{i+2}), (b_{i+1}b_{i+2},b_{i+3}), \ldots
(b_{j-1}b_j,c), (b_jc,b_i), (cb_i,b_{i+1}))
&\cr
&\equiv C_1. &\cr
}$$

\ind Also $b_jb_{j+1} = cb_{j+1}$, so $(b_jb_{j+1},b_{j+2}) =
(cb_{j+1},b_{j+2})$.

\ind If $i-1 \ne j+1$ then $b_{i+1} \sim_{b_{i-1}b_i,P} b_j,b_{j+1}$,
so by theorem~2.17(vi) $b_{i+1} \sim_{b_{i-1}b_i,P} c$;

\ind whereas if $i-1 = j+1$ then by theorem~2.17(vii) $b_{i+1}
\sim_{b_{i-1}b_i,P} b_j \sim_{b_{i-1}b_i,P} c$.

\ind Thus in either case $b_{i+1} \sim_{b_{i-1}b_i,P} c$,
so $(b_{i-1}b_i,b_{i+1}) = (b_{i-1}b_i,c)$;

\ind so
$$\eqqalign{}{
C \cap (X_2)
&\equiv ((b_0b_1,b_2),(b_1b_2,b_3), \ldots (b_{n-1}b_0,b_1), X_2) &\cr
&\subseteq ((b_jb_{j+1},b_{j+2}), (b_{j+1}b_{j+2},b_{j+3}), \ldots
(b_{i-1}b_i,b_{i+1}), X_2) &\cr
&= ((cb_{j+1},b_{j+2}), (b_{j+1}b_{j+2},b_{j+3}), \ldots
(b_{i-1}b_i,c), (b_ic,b_{j+1}))
&\cr
&\equiv C_2. &\cr
}$$

\ind Thus $C_1 = C \cap (X_1)$ and $C_2 = C \cap (X_2)$.

\medbreak

\ind (iv)

\ind Now $b_i \out b_jb_{j+1} = b_jc = b_{j+1}c$,

\ind so $b_j,b_{j+1} \out b_ic$,

\ind so since $\B(b_{j+1},c,b_j)$ this gives $b_{j+1} \simapart_{b_ic,P} b_j$;

\ind and, since $c,b_i,b_{i+1},\ldots b_j$ define a pointed cell, $b_j
\sim_{b_ic,P} b_{i+1}$;

\ind so $b_{j+1} \simapart_{b_ic,P} b_j \sim_{b_ic,P} b_{i+1}$,

\ind so $X_2 \equiv \compl{X_1}$,

\ind so $\disj((X_1),(X_2))$,

\ind so, by part~(iii) and theorem~2.88(ii), $\disj(C_1,C_2)$.

This proves the theorem. \qed }

\theorem 2.103. Consider any pointed cell $C$, with vertices
$b_0,\ldots \allowbreak b_{n-1}$. For any unequal $i,j:\Z_n$, and any points
$c,d$ such that $\B(b_i,c,b_{i+1})$ and $\B(b_j,d,b_{j+1})$, define a pointed
cell $C_1$ with vertices $c,b_{i+1},b_{i+2},\ldots b_j,d$ and a pointed cell
$C_2$ with vertices $d,b_{j+1},b_{j+2},\ldots b_i,c$. Then

\item{(i)} $C_1$ and $C_2$ are pointed cells, as claimed,

\item{(ii)} $(C) = (C_1,C_2)$ (as polygons),

\item{(iii)} $C_1 = C \cap (X_1)$ and $C_2 = C \cap (X_2)$, where the halfplane
$X_1 \equiv (cd,b_{i+1})$ and $X_2 \equiv (cd,b_{j+1})$,

\item{(iv)} $b_{i+1} \simapart_{cd,P} b_{j+1}$ and $\disj(C_1,C_2)$.

\indentedlayout{

\proof

Consider any such cell $C$ (in a plane $P$) and $i,j:\Z_n$ and points $c,d$ and
pointed cells $C_1,C_2$, as stated.

\ind (i)

\ind Suppose $i = j+1$.

\iind By theorem~2.83(i) $b_i,b_{i+1},\ldots b_j$ define a pointed cell,

\iind hence by theorem~2.83(v) so do $c,b_{i+1},\ldots b_j,d$.

\ind This shows that if $i = j+1$ then $C_1$ is a pointed cell.

\ind Suppose $i \ne j+1$.

\iind By theorem~2.83(iii) $b_i,b_{i+1}, \ldots b_j,b_{j+1}$ define a
pointed cell,

\iind hence by theorem~2.83(iv) so do $c,b_{i+1}, \ldots b_j,b_{j+1}$,

\iind hence by theorem~2.83(ii,iv) so do $c,b_{i+1}, \ldots b_j,d$,

\ind This shows that if $i \ne j+1$ then $C_1$ is a pointed cell.

\ind Thus in either case $C_1$ is a pointed cell.

\ind Suppose $j = i+1$.

\iind By theorem~2.83(i) $b_j,b_{j+1},\ldots b_i$ define a pointed cell,

\iind hence by theorem~2.83(v) so do $d,b_{j+1},\ldots b_i,c$.

\ind This shows that if $j = i+1$ then $C_2$ is a pointed cell.

\ind Suppose $j \ne i+1$.

\iind By theorem~2.83(iii) $b_j,b_{j+1}, \ldots b_i,b_{i+1}$ define a
pointed cell,

\iind hence by theorem~2.83(iv) so do $d,b_{j+1}, \ldots b_i,b_{i+1}$,

\iind hence by theorem~2.83(ii,iv) so do $d,b_{j+1}, \ldots b_i,c$,

\ind This shows that if $j \ne i+1$ then $C_2$ is a pointed cell.

\ind Thus in either case $C_2$ is a pointed cell.

\medbreak

\ind (ii)

\ind We have $i-j \ne 1 \OR i-j \ne -1$,

\ind i.e., $i \ne j+1 \OR j \ne i+1$.

\ind Suppose $i \ne j+1$.

\iind By theorem~2.102(i) $d,b_i,b_{i+1},\ldots b_j$ define a
pointed cell, $D_1$,

\iind and $d,b_{j+1},\ldots b_i$ define a pointed cell, $D_2$.

\iind Then $d \out b_ib_{i+1} = b_ic$,

\iind so there is a triangular cell $T \equiv \tricell{b_i}cd$.

\iind Then
$$\eqqalign\quad{
(C) &= (D_1,D_2) &\text{by theorem~2.102(ii)} \cr
&\equiv (D_1) \cup (D_2) &\cr
&= (C_1,T) \cup (D_2) &\text{by theorem~2.102(ii)} \cr
&\equiv (C_1) \cup (T,D_2) & \cr
&= (C_1) \cup (C_2) &\text{by theorem~2.101(ii)} \cr
&\equiv (C_1,C_2). & \cr
}$$

\ind This shows that $i \ne j+1 \imp (C) = (C_1,C_2)$.

\ind Similarly (swapping $i \leftrightarrow j$) we show $j \ne i+1 \imp (C) =
(C_1,C_2)$.

\ind Thus in both cases $(C) = (C_1,C_2)$.

\medbreak

\ind (iii)

\ind By part~(ii) and theorem~2.87(iii) $(C_1) \subseteq (C)$ and $(C_2)
\subseteq (C)$ (as polygons),

\ind and so by theorem~2.85(xiii) $C_1 \subseteq C$ and $C_2 \subseteq C$ (as
cells).

\ind $X_1$ is one of the halfplanes in $C_1$, so $C_1 \subseteq (X_1)$.

\ind $X_2$ is one of the halfplanes in $C_2$, so $C_2 \subseteq (X_2)$.

\ind Thus $C_1 \subseteq C \cap (X_1)$ and $C_2 \subseteq C \cap (X_2)$.

\ind For the converse, $b_ib_{i+1} = cb_{i+1}$, so $(b_ib_{i+1},b_{i+2}) =
(cb_{i+1},b_{i+2})$.

\ind By theorem~2.17(vii) $b_{j+1} \sim_{b_{j-1}b_j,P} d$, so
$(b_{j-1}b_j,b_{j+1}) = (b_{j-1}b_j,d)$.

\ind If $j = i+1$ then by theorem~2.17(vii)
$b_{j+2} \sim_{b_jb_{j+1},P} b_i \sim_{b_jb_{j+1},P} c$;

\ind whereas if $i = j+1$ then by theorem~2.17(vii)
$b_{j+2} \equiv b_{i+1} \sim_{b_jb_{j+1},P} c$;

\ind and if $j \ne i+1$ and $i \ne j+1$ then $b_{j+2} \sim_{b_jb_{j+1},P}
b_i,b_{i+1}$, so by theorem~2.17(vi) $b_{j+2} \sim_{b_jb_{j+1},P} c$.

\ind Thus in all three cases $b_{j+2} \sim_{b_jb_{j+1},P} c$,

\ind so since $b_jb_{j+1} = b_jd$ this gives $(b_jb_{j+1},b_{j+2}) = (b_jd,c)$.

\ind Hence
$$\eqqalign{}{
C \cap (X_1)
&\equiv ((b_0b_1,b_2),(b_1b_2,b_3), \ldots (b_{n-1}b_0,b_1), X_1) &\cr
&\subseteq ((b_ib_{i+1},b_{i+2}), (b_{i+1}b_{i+2},b_{i+3}), \ldots
(b_{j-1}b_j,b_{j+1}), (b_jb_{j+1},b_{j+2}), X_1) &\cr
&= ((cb_{i+1},b_{i+2}), (b_{i+1}b_{i+2},b_{i+3}), \ldots
(b_{j-1}b_j,d), (b_jd,c), (dc,b_{i+1}))
&\cr
&\equiv C_1. &\cr
}$$

\ind Similarly (swapping $i,c \leftrightarrow j,d$) we show $C \cap (X_2)
\subseteq C_2$.

\ind Thus $C_1 = C \cap (X_1)$ and $C_2 = C \cap (X_2)$.

\medbreak

\ind (iv)

\ind Since $c,b_{i+1},\ldots b_j,d$ and $d,b_{j+1},\ldots
b_i,c$ both define pointed cells, $b_j,b_{j+1} \out cd$,

\ind so since $\B(b_{j+1},d,b_j)$ this gives $b_{j+1} \simapart_{cd,P} b_j$;

\ind and, since $c,b_{i+1},\ldots b_j,d$ define a pointed cell, $b_j
\sim_{cd,P} b_{i+1}$;

\ind so $b_{j+1} \simapart_{cd,P} b_j \sim_{cd,P} b_{i+1}$,

\ind so $X_2 \equiv \compl{X_1}$,

\ind so $\disj((X_1),(X_2))$,

\ind so, by part~(iii) and theorem~2.88(ii), $\disj(C_1,C_2)$.

This proves the theorem. \qed }

\theorem 2.104. For any pointed cell $C$ in a plane $P$, with vertices
$b_0,\ldots b_{n-1}$, and any halfplane $X \equiv (l,a)$ in $P$ such that
$\forall i:\Z_n\ (b_i \in l \OR b_i \in \int_P X)$, we have $C \subseteq (X)$.

\indentedlayout{

\proof

Consider any such pointed cell $C$ and halfplane $X$ in a plane $P$.

\ind Choose $i:\Z_n$.

\ind Define the triangular cells $T_j \equiv \tricell{b_i}{b_j}{b_{j+1}}$, for
all $j:\Z_n$ such that $i \ne j,j+1$;

\ind Then by theorem~2.96(ii) $(C) = (T_{i+1},T_{i+2},\ldots T_{i-2})$.

\ind Consider any $j:\Z_n$ such that $i \ne j,j+1$.

\iind We have $b_i \in l \OR b_i \sim_{lP} a$ and
$b_j \in l \OR b_j \sim_{lP} a$ and $b_{j+1} \in l \OR b_{j+1} \sim_{lP} a$,

\iind so by theorem~2.79(viii) $T_j \subseteq (X)$,

\iind so by theorem~2.85(xiii) $(T_j) \subseteq ((X))$.

\ind This shows that $\forall j:\closeopen{i+1,i-1}\ (T_j) \subseteq ((X))$,

\ind so by theorem~2.87(iv) $(C) \subseteq ((X))$,

\ind so by theorem~2.85(xiii) $C \subseteq (X)$.

This proves the theorem. \qed }

\theorem 2.105. For any pointed cell $C$ in a plane $P$, with vertices
$b_0,\ldots b_{n-1}$, and any halfplane $X \equiv (l,a)$ in $P$, such that
$\forall i:\Z_n\ (b_i \in l \OR b_i \out l)$, exactly one of the conditions

\item{(a)} $\forall i:\Z_n\ (b_i \in l \OR b_i \in \int_P X)$

\item{(b)} $\forall i:\Z_n\ (b_i \in l \OR b_i \in \int_P \compl X)$

\item{(c)} $\exists i,j:\Z_n\ (i \ne j-1,j,j+1 \and b_i,b_j \in l)$

\item{(d)} $\exists i,j:\Z_n\ (i \ne j,j+1 \and b_i \in l \and b_j
\simapart_{lP} b_{j+1})$

\item{(e)} $\exists i,j:\Z_n\ (i \ne j \and b_i \simapart_{lP} b_{i+1} \and
b_j \simapart_{lP} b_{j+1})$

\smallskip\f
holds.

\indentedlayout{

\proof

Consider any such cell $C$ and halfplane $X \equiv (l,a)$.

\ind Since $\forall i:\Z_n\ (b_i \in l \OR b_i \out l)$,
we have $\forall i:\Z_n\ (b_i \in l \OR b_i \in \int_P X \OR b_i \in \int_P
\compl X)$.

\ind Since the three disjuncts, $b_i \in l$ and $b_i \in \int_P X$ and $b_i \in
\int_P \compl X$, are mutually exclusive, this means that $b_i \in l$ and $b_i
\in \int_P X$ and $b_i \in \int_P \compl X$ are all decidable, for each $i$.

\ind Hence at least one of conditions

\iind (a) $\forall i:\Z_n\ (b_i \in l \OR b_i \in \int_P X)$

\iind (b) $\forall i:\Z_n\ (b_i \in l \OR b_i \in \int_P \compl X)$

\iind (cde) $\exists k:\Z_n\ b_k \in \int_P X \and \exists k':\Z_n\ b_{k'} \in
\int_P \compl X$

\ind holds.

\ind Suppose condition~(cde) holds.

\iind Choose $k,k':\Z_n$ such that $b_k \in \int_P X$ and
$b_{k'} \in \int_P \compl X$. (Then $k \ne k'$.)

\iind Choose the $i:\Z_n$ with minimum $i-k'$ such that $b_{i+1} \in \int_P X$.

\iind Choose the $j:\Z_n$ with minimum $j-k$ such that $b_{j+1} \in \int_P
\compl X$.

\iind Since $b_{i+1} \in \int_P X$ and $b_{j+1} \in \int_P \compl X$
we must have $i \ne j$.

\iind Note that $X = (l,b_{i+1})$ and $\compl X = (l,b_{j+1})$.

\iind Also $b_i \in l \OR b_i \in \int_P \compl X$ and
$b_j \in l \OR b_j \in \int_P X$.

\iind Suppose $b_i,b_j \in l$.

\iiind Since $b_i \in l$ and $b_{j+1} \in \int_P \compl X$ we must have $i \ne
j+1$.

\iiind Since $b_j \in l$ and $b_{i+1} \in \int_P X$ we must have $j \ne i+1$.

\iiind Thus condition~(c) holds.

\iind This shows that $b_i,b_j \in l \imp \text{(c)}$.

\iind Suppose $b_i \in l$ and $b_j \in \int_P X$.

\iiind Since $b_i \in l$ and $b_{j+1} \in \int_P \compl X$ we must have $i \ne
j+1$.

\iiind Since $b_j \in \int_P X$ and $b_{j+1} \in \int_P \compl X$ we have $b_j
\simapart_{lP} b_{j+1}$.

\iiind Thus condition~(d) holds.

\iind This shows that $b_i \in l \and b_j \in \int_P X \imp \text{(d)}$.

\iind Similarly (swapping free variables $i \leftrightarrow j$) $b_i \in \int_P
\compl X \and b_j \in l \imp \text{(d)}$.

\iind Suppose $b_i \in \int_P \compl X$ and $b_j \in \int_P X$.

\iiind Then $b_i \simapart_{lP} b_{i+1}$ and $b_j \simapart_{lP} b_{j+1}$.

\iiind Thus condition~(e) holds.

\iind This shows that $b_i \in \int_P \compl X \and b_j \in \int_P X \imp
\text{(e)}$.

\iind Thus at least one of conditions~(c), (d) and (e) holds.

\ind This shows that if condition~(cde) holds then condition~(c), (d) or (e)
holds.

\ind Thus at least one of conditions~(a--e) holds.

\ind If both (a) and (b) hold then $\forall i:\Z_n\ b_i \in l$,

\ind contrary to the fact that any three of $b_0,\ldots b_{n-1}$ are
contralinear.

\ind Hence conditions~(a) and (b) are incompatible.

\ind Assume condition~(c) holds.

\iind Choose $i,j$ as in condition~(c).

\iind By theorem~2.101 define pointed cells $C_1$ with vertices
$b_i,b_{i+1},\ldots b_j$ and $C_2$ with vertices $b_j,b_{j+1},\ldots b_i$.

\iind Then $l = b_ib_j$ and $b_{i+1}, b_{i+2}, \ldots b_{j-1} \simapart_{lP}
b_{j+1}, b_{j+2},\ldots b_{i-1}$,

\iind which rules out conditions~(a), (b), (d) and (e).

\ind This shows that condition~(c) is incompatible with (a), (b), (d) and (e).

\ind Assume condition~(d) holds.

\iind Choose $i,j$ as in condition~(d).

\iind Since $b_j \simapart_{lP} b_{j+1}$ choose a point $c \from l$ such that
$\B(b_j,c,b_{j+1})$.

\iind By theorem~2.102 define pointed cells $C_1$ with vertices
$c,b_i,b_{i+1},\ldots b_j$ and $C_2$ with vertices $c,b_{j+1},\ldots b_i$.

\iind Then $l = cb_i$ and $b_{i+1}, b_{i+2},\ldots b_j \simapart_{lP} b_{j+1},
b_{j+2},\ldots b_{i-1}$,

\iind which rules out conditions~(a), (b) and (e).

\ind This shows that condition~(d) is incompatible with (a), (b) and (e).

\ind Assume condition~(e) holds.

\iind Choose $i,j$ as in condition~(e).

\iind Since $b_i \simapart_{lP} b_{i+1}$ choose a point $c \from l$ such that
$\B(b_i,c,b_{i+1})$.

\iind Since $b_j \simapart_{lP} b_{j+1}$ choose a point $d \from l$ such that
$\B(b_j,d,b_{j+1})$.

\iind By theorem~2.103 define pointed cells $C_1$ with vertices
$c,b_{i+1},b_{i+2},\ldots b_j,d$ and $C_2$ with vertices
$d,b_{j+1},b_{j+2},\ldots b_i,c$.

\iind Then $l = cd$ and $b_{i+1},b_{i+2},\ldots b_j \simapart_{lP}
b_{j+1},b_{j+2},\ldots b_i$,

\iind which rules out conditions~(a) and (b).

\ind This shows that condition~(e) is incompatible with (a) and (b).

\ind Thus exactly one of conditions~(a--e) holds.

This proves the theorem. \qed }

\theorem 2.106. For any cells $C,D$ in a plane $P$, where $D$ is a pointed cell
with vertices $b_0,\ldots b_{n-1}$,

\item{(i)} $C \subsetll D \iff \exists i:\Z_n\ b_i \in \ext_P C$

\item{(ii)} $D \subseteq C \iff \forall i:\Z_n\ b_i \notin \ext_P C$

\item{(iii)} $\forall i:\Z_n\ b_i \in \int_P C \imp \forall d\from P\ (d \in
\int_P C \OR d \in \ext_P D)$

\smallskip\f
where we assume lsCPH in parts~(i,ii).

\indentedlayout{

\proof

Consider any cells $C,D$ in a plane $P$, where $D$ is a pointed cell with
vertices $b_0,\ldots b_{n-1}$.

\ind (i) (Assume lsCPH)

\ind Suppose $C \subsetll D$.

\iind Choose a point $a \in \ext_P C$ such that $a \in \int_P D$.

\iind Choose an arbitrary $k:\Z_n$.

\iind By theorem~2.82(v) $a \apart b_k$,

\iind so by theorem~2.98(ii) (using lsCPH)
choose a point $g_0$ such that $\B(b_k,a,g_0)$ and $\forall g\ (\B(b_k,g_0,g)
\imp g \in \ext_P D)$.

\iind Choose a point $g$ such that $\B(b_k,g_0,g)$.

\iind Then $\B_4(b_k,a,g_0,g)$, so $\B(b_k,a,g)$.

\iind Also $g \in \ext_P D$,

\iind so choose $l:\Z_n$ such that $g \simapart_{b_lb_{l+1},P} b_{l+2}$.

\iind Note that $l \ne k-1,k$, since $l=k-1;k$ would imply by theorem~2.17(vii)
$a \sim_{b_lb_{l+1},P} g \simapart_{b_lb_{l+1},P} b_{l+2}$, hence $a \in \ext_P
D$, which is untrue.

\iind Then $g \simapart_{b_lb_{l+1},P} b_{l+2} \sim_{b_lb_{l+1},P} a$,

\iind so choose a point $h\from b_lb_{l+1}$ such that $\B(a,h,g)$.

\iind Then $\B_4(b_k,a,h,g)$, so $\B(b_k,a,h)$.

\iind By theorem~2.23(ix) $h \sim_{b_l} b_{l+1} \OR h \sim_{b_{l+1}} b_l$.

\iind Suppose $h \sim_{b_l} b_{l+1}$.

\iiind Define an inductive hypothesis, $P_j$, for any $j:\closeopen{l,k-1}$, as
\newline $\exists h\ (\B(b_k,a,h) \and h \sim_{b_j} b_{j+1}) \OR \exists i:\Z_n\
b_i \in \ext_P C$.

\iiind Then we have $P_l$ already.

\iiind Consider any $j:\closeopen{l,k-2}$ such that $P_j$ holds.

\iiiind Since $l \ne k-1,k$ we can say $j \ne k-2,k-1,k$.

\iiiind Suppose $\exists h\ (\B(b_k,a,h) \and h \sim_{b_j} b_{j+1})$.

\iiiiind Choose such a point $h$.

\iiiiind By theorem~2.72(xiv) $b_k;h \in \ext_P C$.

\iiiiind If $b_k \in \ext_P C$ then $P_{j+1}$ holds.

\iiiiind Suppose $h \in \ext_P C$.

\iiiiiind By theorem~2.72(v) $h \apart b_{j+1} \OR b_{j+1} \in \ext_P C$.

\iiiiiind If $b_{j+1} \in \ext_P C$ then $P_{j+1}$ holds.

\iiiiiind Suppose $h \apart b_{j+1}$.

\iiiiiiind Then by theorem~2.23(xi) $\B(b_j,h,b_{j+1}) \OR \B(b_j,b_{j+1},h)$.

\iiiiiiind If $\B(b_j,h,b_{j+1})$ then by theorem~2.72(xiv) $b_j;b_{j+1} \in
\ext_P C$, hence $P_{j+1}$ holds.

\iiiiiiind Suppose $\B(b_j,b_{j+1},h)$.

\iiiiiiiind Then since $b_j \out b_kb_{j+1}$ theorem~2.17(viii) gives
$h \simapart_{b_kb_{j+1},P} b_j \simapart_{b_kb_{j+1},P} b_{j+2}$.

\iiiiiiiind Also since $b_j \out b_{j+1}b_{j+2}$ theorem~2.17(viii) gives
$h \simapart_{b_{j+1}b_{j+2},P} b_j \sim_{b_{j+1}b_{j+2},P} a$,

\iiiiiiiind so choose a point $h' \from b_{j+1}b_{j+2}$ such that $\B(a,h',h)$.

\iiiiiiiind Then $\B_4(b_k,a,h',h)$, so $\B(b_k,a,h')$ and $\B(b_k,h',h)$.

\iiiiiiiind Moreover, note that $b_k,a,h',h \in b_ka$ and $h \out b_kb_{j+1}$,

\iiiiiiiind so by theorem~2.17(vii,viii) $h' \sim_{b_kb_{j+1},P} h
\simapart_{b_kb_{j+1},P} b_j \simapart_{b_kb_{j+1},P} b_{j+2}$,

\iiiiiiiind so since $b_kb_{j+1} \apart b_{j+1}b_{j+2}$ theorem~2.23(vi) gives
$h' \sim_{b_{j+1}} b_{j+2}$.

\iiiiiiiind Thus $\exists h'\ (\B(b_k,a,h') \and h' \sim_{b_{j+1}} b_{j+2})$,
hence $P_{j+1}$.

\iiiiiiind This shows that $\B(b_j,b_{j+1},h) \imp P_{j+1}$.

\iiiiiiind Thus in both cases we have $P_{j+1}$.

\iiiiiind This shows that $h \apart b_{j+1} \imp P_{j+1}$.

\iiiiiind In both cases we have $P_{j+1}$.

\iiiiind This shows that $h \in \ext_P C \imp P_{j+1}$.

\iiiiind In both cases we have $P_{j+1}$.

\iiiind This shows that $\exists h\ (\B(b_k,a,h) \and h \sim_{b_j} b_{j+1})
\imp P_{j+1}$.

\iiiind Thus both disjuncts of $P_j$ imply $P_{j+1}$.

\iiind This shows that $\forall j:\closeopen{l,k-2}\ (P_j \imp P_{j+1})$.

\iiind Hence by induction $P_{k-2}$ holds.

\iiind Suppose $\exists h\ (\B(b_k,a,h) \and h \sim_{b_{k-2}} b_{k-1})$.

\iiiind Choose such a point $h$.

\iiiind Since $a \out b_{k-1}b_k$ theorem~2.17(vii) gives
$h \sim_{b_{k-1}b_k,P} a \sim_{b_{k-1}b_k,P} b_{k-2}$,

\iiiind so since $h \in b_{k-2}b_{k-1}$ and $b_{k-2}b_{k-1} \apart b_{k-1}b_k$
theorem~2.23(vi) gives $h \sim_{b_{k-1}} b_{k-2}$.

\iiiind Hence by theorem~2.23(x) $\B(b_{k-2},h,b_{k-1})$.

\iiiind Now since $\B(b_k,a,h)$ theorem~2.72(xiv) gives $b_k;h \in \ext_P C$,

\iiiind and if $h \in \ext_P C$ theorem~2.72(xiv) again gives $b_{k-2};b_{k-1}
\in \ext_P C$,

\iiiind so in all three cases $\exists i:\Z_n\ b_i \in \ext_P C$.

\iiind This shows that $\exists h\ (\B(b_k,a,h) \and h \sim_{b_{k-2}} b_{k-1})
\imp \exists i:\Z_n\ b_i \in \ext_P C$.

\iiind Thus both disjuncts of $P_{k-2}$ imply $\exists i:\Z_n\ b_i \in \ext_P
C$.

\iind This shows that $h \sim_{b_l} b_{l+1} \imp \exists i:\Z_n\ b_i \in \ext_P
C$.

\iind Similarly we show $h \sim_{b_{l+1}} b_l \imp \exists i:\Z_n\ b_i \in
\ext_P C$.

\iind Thus in both cases $\exists i:\Z_n\ b_i \in \ext_P C$.

\ind This shows that $C \subsetll D \imp \exists i:\Z_n\ b_i \in \ext_P C$.

\ind Conversely, suppose $\exists i:\Z_n\ b_i \in \ext_P C$.

\iind Choose such an $i$.

\iind Choose a point $c$ such that $\B(b_{i+1},c,b_{i+2})$.

\iind Then $c \in P$, and $c \in b_{i+1}b_{i+2}$ but $b_i \out b_{i+1}b_{i+2}$,
so $c \apart b_i$,

\iind so by theorem~2.72(xi) choose a point $d$ such that $\B(b_i,d,c)$ and $d
\in \ext_P C$.

\iind For any $j:\closeopen{i+3,i-1}$, since $b_i \sim_{b_jb_{j+1},P} b_{i+1},
b_{i+2},b_{j+2}$ theorem~2.17(vi) gives $c \sim_{b_jb_{j+1},P} b_{i+1},b_{i+2}$,
so $d \sim_{b_jb_{j+1},P} b_i,c$, so $d \sim_{b_jb_{j+1},P} b_{j+2}$.~(1)

\iind We shall show the same thing holds for $j=i-1;i;i+1;i+2$.

\iind If $n=3$, since $b_{i+1} \out b_{i-1}b_i$ theorem~2.17(vii) gives
$b_{i+1} \sim_{b_{i-1}b_i,P} c \sim_{b_{i-1}b_i,P} d$.

\iind Suppose $n>3$.

\iiind Since $b_{i+1} \sim_{b_{i-1}b_i,P} b_{i+2}$ theorem~2.17(vi) gives $c
\sim_{b_{i-1}b_i,P} b_{i+1},b_{i+2}$,

\iiind so $c \out b_{i-1}b_i$ and by theorem~2.17(vii) $d \sim_{b_{i-1}b_i,P}
c$,

\iiind which gives $d \sim_{b_{i-1}b_i,P} c \sim_{b_{i-1}b_i,P} b_{i+1}$.

\iind This shows that $n>3 \imp d \sim_{b_{i-1}b_i,P} b_{i+1}$.

\iind Thus in either case $d \sim_{b_{i-1}b_i,P} b_{i+1}$.~(2)

\iind Since $b_{i+2} \out b_ib_{i+1}$ theorem~2.17(vii) gives $b_{i+2}
\sim_{b_ib_{i+1},P} c \sim_{b_ib_{i+1},P} d$.~(3)

\iind Similarly since $b_i \out b_{i+1}b_{i+2}$ theorem~2.17(vii) gives
$d \sim_{b_{i+1}b_{i+2},P} b_i \sim_{b_{i+1}b_{i+2},P} b_{i+3}$.~(4)

\iind Suppose $n>3$.

\iiind Since $b_{i+1} \out b_{i+2}b_{i+3}$ theorem~2.17(vii) gives $c
\sim_{b_{i+2}b_{i+3},P} b_{i+1} \sim_{b_{i+2}b_{i+3},P} b_i$,

\iiind so by theorem~2.17(vi) $d \sim_{b_{i+2}b_{i+3},P} b_i,c$,

\iiind so $d \sim_{b_{i+2}b_{i+3},P} b_i \sim_{b_{i+2}b_{i+3},P} b_{i+4}$.

\iind This shows that $n>3 \imp d \sim_{b_{i+2}b_{i+3},P} b_{i+4}$.~(5)

\iind By (1--5), $\forall j:\Z_n\ d \sim_{b_jb_{j+1},P} b_{j+2}$,
i.e., $d \in \int_P D$.

\iind Hence $C \subsetll D$.

\ind This shows that $\exists i:\Z_n\ b_i \in \ext_P C \imp C \subsetll D$.

\ind Thus $C \subsetll D \iff \exists i:\Z_n\ b_i \in \ext_P C$.

\medbreak

\ind (ii) is the contrapositive of (i).

\medbreak

\ind (iii)

\ind Suppose $\forall i:\Z_n\ b_i \in \int_P C$.

\iind Consider any point $d\from P$.

\iiind Choose $i:\Z_n$.

\iiind By theorem~2.96(i) $(D) = (T_{i+1}, T_{i+2}, \ldots T_{i-2})$, where,
for any $j:\closeopen{i+1,i-1}$, $T_j \equiv \tricell{b_i}{b_j}{b_{j+1}}$.

\iiind Consider any $j:\closeopen{i+1,i-1}$.

\iiiind Then $b_i,b_j, b_{j+1} \in \int_P C$,

\iiiind so by theorem~2.79(ix) $d \in \int_P C \OR d \in \ext_P T_j$.

\iiind This shows that $\forall j:\closeopen{i+1,i-1}\ (d \in \int_P C \OR d
\in \ext_P T_j)$.

\iiind Hence $d \in \int_P C \OR \forall j:\closeopen{i+1,i-1}\ d
\in \ext_P T_j$,

\iiind so by theorem~2.96(iii) $d \in \int_P C \OR d \in \ext_P D$.

\iind This shows that $\forall d\from P\ (d \in \int_P C \OR d \in \ext_P D)$.

\ind This shows that $\forall i:\Z_n\ b_i \in \int_P C \imp \forall d\from P\ (d
\in \int_P C \OR d \in \ext_P D)$.

This proves the theorem. \qed }

\defn A polygon $(C_1,\ldots C_n)$ is \i{pointed} iff all the cells $C_1,\ldots
C_n$ are pointed.

\theorem 2.107. Any pointed polygon is bounded.

\indentedlayout{

\proof

Consider any pointed polygon $(C_1,\ldots C_n)$.

\ind By theorem~2.98(i) the pointed cells $C_1,\ldots C_n$ are bounded.

\ind so by theorem~2.92(iii) the polygon $(C_1,\ldots C_n)$ is bounded.

This shows that any pointed polygon is bounded. \qed }

\defn A sequence of lines, $(l_1,\ldots l_n)$, is \i{definite} iff
$$ \bigwedge_{i,j,k=1}^n\ \bigl( \exists a\ a \in l_i,l_j,l_k \OR
\forall a\ a \out l_i;l_j;l_k \bigr). $$

\theorem 2.108. For any pointed cell $C$ and any cell $D$, where
$\conlines(C) \cup \conlines(D)$ is definite, $C \cap D$ either equals a pointed
cell, with construction lines from $\conlines(C) \cup \conlines(D)$, or is
uninhabited.

\indentedlayout{

\proof

Consider any pointed cell $C$, with vertices $b_0,\ldots b_{m-1}$, and any cell
$D$, where $\conlines(C) \cup \conlines(D)$ is definite.

\ind Thus $C \equiv (X_0,\ldots X_{m-1})$, where $\forall i:\Z_m\ X_i \equiv
(b_ib_{i+1},b_{i+2})$,

\ind and $D \equiv (Y_0,\ldots Y_{n-1})$, for some halfplanes $Y_0 \equiv
(l_0,a_0),\, \ldots \, Y_{n-1} \equiv (l_{n-1},a_{n-1})$.

\ind We are assuming the sequence of construction lines $(b_0b_1,\ldots,
b_{m-1}b_0,l_0,\ldots \allowbreak l_{n-1})$ is definite.

\ind Define an inductive hypothesis, $P_r$, for any $r:\Z_n$, as: $(X_0,\ldots
X_{m-1},Y_0,\ldots Y_{r-1})$ either equals a pointed cell, with construction
lines from $b_0b_1,\ldots, b_{m-1}b_0,\allowbreak l_0,\ldots \allowbreak
l_{r-1}$, or is uninhabited.

\ind Then $P_0$ holds by hypothesis.

\ind Consider any $r:\set{0,\ldots n-2}$ such that $P_r$ holds.

\iind Suppose $(X_0,\ldots X_{m-1},Y_0,\ldots Y_{r-1}) = E$, where $E$ is a
pointed cell with vertices $e_0,\ldots e_{p-1}$ and $\conlines(E) \subseteq
(b_0b_1,\ldots, b_{m-1}b_0,\allowbreak l_0,\ldots \allowbreak l_{r-1})$.

\iiind Consider any $k:\Z_p$.

\iiiind Now $e_{k-1}e_k \meets_{e_k} e_ke_{k+1}$ (using arithmetic in $\Z_p$),
where $e_{k-1}e_k$ and $e_ke_{k+1}$ are construction lines of $E$,

\iiiind and by hypothesis $e_{k-1}e_k$ and $e_ke_{k+1}$ are two of the lines
$b_0b_1,\ldots b_{m-1}b_0,\allowbreak l_0,\ldots \allowbreak l_{r-1}$.

\iiiind By the definiteness hypothesis, $\exists a\ a \in
e_{k-1}e_k,e_ke_{k+1},l_r \OR \forall a\ a \out e_{k-1}e_k;e_ke_{k+1};l_r$,

\iiiind so $e_k \in l_r \OR e_k \out l_r$, respectively.

\iiind This shows that $\forall k:\Z_p\ (e_k \in l_r \OR e_k \out l_r)$.

\iiind Hence, applying theorem~2.105 to the cell $E$ and the halfplane $Y_r$,
one of the cases~(a)--(e) in that theorem must hold.

\iiind Suppose case~(a): $\forall k:\Z_p\ (e_k \in l_r \OR e_k \in \int_P Y_r)$.

\iiiind Then by theorem~2.104 $E \subseteq (Y_r)$,

\iiiind so
$$\eqalign{
(X_0,\ldots X_{m-1},Y_0,\ldots Y_r)
&\equiv (X_0,\ldots X_{m-1},Y_0,\ldots Y_{r-1}) \cap (Y_r)
\cr&
= E \cap (Y_r)
= E
}$$

\iiiind so $P_{r+1}$ holds.

\iiind This shows that case~(a) $\imp P_{r+1}$.

\iiind Suppose case~(b): $\forall k:\Z_p\ (e_k \in l_r \OR e_k \in \int_P
\compl{Y_r})$.

\iiiind Then by theorem~2.104 $E \subseteq (\compl{Y_r})$,

\iiiind so
$$\eqalign{
(X_0,\ldots X_{m-1},Y_0,\ldots Y_r)
&\equiv (X_0,\ldots X_{m-1},Y_0,\ldots Y_{r-1}) \cap (Y_r)
\cr&
= E \cap (Y_r)
\subseteq (\compl{Y_r}) \cap (Y_r)
}$$

\iiiind and so is uninhabited.

\iiiind Thus $P_{r+1}$ holds.

\iiind This shows that case~(b) $\imp P_{r+1}$.

\iiind Suppose case~(c): $\exists i,j:\Z_p\ (i \ne j-1,j,j+1 \and e_i,e_j \in
l_r)$.

\iiiind Choose such $i,j$.

\iiiind Then $e_i \apart e_j$ and $e_ie_j = l_r$.

\iiiind By theorem~2.101 $e_i,e_{i+1},\ldots e_j$ defines a pointed cell $E_1$
and $e_j,e_{j+1},\ldots e_i$ defines a pointed cell $E_2$.

\iiiind Moreover $e_{i+1} \simapart_{l_rP} e_{j+1}$, so $a_r \sim_{l_rP}
e_{i+1};e_{j+1}$,

\iiiind so $Y_r = (l_r,e_{i+1});\,(l_r,e_{j+1})$,

\iiiind so
$$\eqalign{
(X_0,\ldots X_{m-1},Y_0,\ldots Y_r)
&\equiv (X_0,\ldots X_{m-1},Y_0,\ldots Y_{r-1}) \cap (Y_r)
\cr&
= E \cap (Y_r)
= E_1;E_2.
}$$

\iiiind Note that $\conlines(E_1), \conlines(E_2) \subseteq (e_0e_1,\ldots,
e_{p-1}e_0, l_r) \subseteq \conlines(E) \cup (l_r) \subseteq (b_0b_1,\ldots,
b_{m-1}b_0,l_0,\ldots l_r)$.

\iiiind So $P_{r+1}$ holds.

\iiind This shows that case~(c) $\imp P_{r+1}$.

\iiind Suppose case~(d): $\exists i,j:\Z_p\ (i \ne j,j+1 \and e_i \in l_r \and
e_j \simapart_{l_rP} e_{j+1})$.

\iiiind Choose such $i,j$.

\iiiind Choose a point $c \from l_r$ such that $\B(e_j,c,e_{j+1})$.

\iiiind By theorem~2.102 $c,e_i,e_{i+1},\ldots e_j$ defines a pointed cell $E_1$
and $c,e_{j+1},\ldots e_i$ defines a pointed cell $E_2$.

\iiiind So $c \apart e_i$ and $ce_i = l_r$.

\iiiind Moreover $e_{i+1} \simapart_{l_rP} e_{j+1}$, so $a_r \sim_{l_rP}
e_{i+1};e_{j+1}$,

\iiiind so $Y_r = (l_r,e_{i+1});\,(l_r,e_{j+1})$,

\iiiind so
$$\eqalign{
(X_0,\ldots X_{m-1},Y_0,\ldots Y_r)
&\equiv (X_0,\ldots X_{m-1},Y_0,\ldots Y_{r-1}) \cap (Y_r)
\cr&
= E \cap (Y_r)
= E_1;E_2.
}$$

\iiiind Note that both $E_1$ and $E_2$ have construction lines from
$e_0e_1,\ldots, e_{p-1}e_0$ (including $e_jc = ce_{j+1} = e_je_{j+1}$) together
with $ce_i = l_r$, and therefore $\conlines(E_1), \conlines(E_2) \subseteq
\conlines(E) \cup (l_r) \subseteq (b_0b_1,\ldots, b_{m-1}b_0,l_0,\ldots l_r)$.

\iiiind So $P_{r+1}$ holds.

\iiind This shows that case~(d) $\imp P_{r+1}$.

\iiind Suppose case (e): $\exists i,j:\Z_p\ (i \ne j \and e_i \simapart_{l_rP}
e_{i+1} \and e_j \simapart_{l_rP} e_{j+1})$.

\iiiind Choose such $i,j$.

\iiiind Choose points $c,d \from l_r$ such that $\B(e_i,c,e_{i+1})$ and
$\B(e_j,d,e_{j+1})$.

\iiiind By theorem~2.103 $c,e_{i+1},e_{i+2},\ldots e_j,d$ defines a pointed cell
$E_1$ and $d,e_{j+1},e_{j+2},\ldots e_i,c$ defines a pointed cell $E_2$.

\iiiind So $c \apart d$ and $cd = l_r$.

\iiiind Moreover $e_{i+1} \simapart_{l_rP} e_{j+1}$, so $a_r \sim_{l_rP}
e_{i+1};e_{j+1}$,

\iiiind so $Y_r = (l_r,e_{i+1});\,(l_r,e_{j+1})$,

\iiiind so
$$\eqalign{
(X_0,\ldots X_{m-1},Y_0,\ldots Y_r)
&\equiv (X_0,\ldots X_{m-1},Y_0,\ldots Y_{r-1}) \cap (Y_r)
\cr&
= E \cap (Y_r)
= E_1;E_2.
}$$

\iiiind Note that both $E_1$ and $E_2$ have construction lines from
$e_0e_1,\ldots, e_{p-1}e_0$ (including $e_ic = ce_{i+1} = e_ie_{i+1}$ and $e_jd
= de_{j+1} = e_je_{j+1}$) together with $cd = l_r$, and therefore
$\conlines(E_1), \conlines(E_2) \subseteq \conlines(E) \cup (l_r) \subseteq
(b_0b_1,\ldots, b_{m-1}b_0,l_0,\ldots l_r)$.

\iiiind So $P_{r+1}$ holds.

\iiind This shows that case~(e) $\imp P_{r+1}$.

\iiind Thus $P_{r+1}$ holds in all five cases (a)--(e).

\iind This shows that, in the case where $(X_0,\ldots X_{m-1},Y_0,\ldots
Y_{r-1})$ equals a pointed cell, $P_{r+1}$ holds.

\iind If $(X_0,\ldots X_{m-1},Y_0,\ldots Y_{r-1})$ is uninhabited then so is
$(X_0,\ldots X_{m-1},Y_0,\ldots Y_r)$, so $P_{r+1}$ holds.

\iind Thus in both cases $P_{r+1}$ holds.

\ind This shows that $\forall r:\set{0,\ldots n-2}\ (P_r \imp P_{r+1})$.

\ind Hence by induction $P_{n-1}$ holds.

\ind That is to say, $(X_0,\ldots X_{m-1},Y_0,\ldots Y_{n-1})$ either equals a
pointed cell, with construction lines from $\conlines(C) \cup \conlines(D)$, or
is uninhabited.

This proves the theorem. \qed }

\theorem 2.109. For any pointed polygon $U$ and any polygon $V$, where
$\conlines(U) \allowbreak \cup \conlines(V)$ is definite, then \i{either} $U
\cap V$ equals a pointed polygon $W$ such that

\item{(a)} $W$ is discrete if both $U$ and $V$ are,

\item{(b)} $W \finer U,V$,

\item{(c)} $\conlines(W) \subseteq \conlines(U) \cup \conlines(V)$,

\smallskip\f
\i{or} $U \cap V$ is uninhabited.

\indentedlayout{

\proof

Consider any pointed polygon $U \equiv (C_1,\ldots C_m)$ and any polygon $V
\equiv (D_1,\ldots D_n)$, where $\conlines(U) \cup \conlines(V)$ is definite.

\ind Then $U \cap V \equiv (C_1 \cap D_1, C_1 \cap D_2, \ldots C_m \cap D_n)$.

\ind For each $i:\set{1,\ldots m}$ and $j:\set{1,\ldots n}$, $\conlines(C_i)
\cup \conlines(D_j)$ is definite, so by theorem~2.108 $C_i \cap D_j$ either
equals a pointed cell $E_{ij}$, with $\conlines(E_{ij}) \subseteq \conlines(C_i)
\cup \conlines(D_j)$, or is uninhabited.

\ind Define $I \equiv \comp{(i,j)}{C_i \cap D_j \text{ equals a pointed
cell}}$

\ind and $I' \equiv \comp{(i,j)}{C_i \cap D_j \text{ is uninhabited}}$.

\ind Suppose $I$ is non-empty.

\iind Choose the pointed polygon $W \equiv \bigcup_{(i,j):I} (E_{ij})$.

\iind Then $U \cap V
\equiv \bigcup_{i=1}^m \bigcup_{j=1}^n (C_i \cap D_j)
= \bigcup_{(i,j):I} (C_i \cap D_j) \cup \bigcup_{(i,j):I'} (C_i \cap D_j) = W$.

\iind If $U$ and $V$ are both discrete then, for all
unequal $(i,j),(i',j')$ in $I$, we have $i \ne i' \OR j \ne j'$, so $ \disj(C_i
\cap D_j,C_{i'} \cap D_{j'})$, so $\disj(E_{ij},E_{i'j'})$; i.e., $W$ is
discrete.

\iind Since each cell $E_{ij}$ in $W$ is equal to $C_i \cap D_j$ we have $W
\finer U,V$.

\iind Moreover $\conlines(W) \subseteq \conlines(U) \cup \conlines(V)$.

\ind This shows that if $I$ is non-empty then $W$ exists with the required
properties.

\ind If, however, $I$ is empty, then $U \cap V \equiv \bigcup_{i=1}^m
\bigcup_{j=1}^n (C_i \cap D_j) = \bigcup_{(i,j):I'} (C_i \cap D_j)$, which is
uninhabited.

This proves the theorem. \qed }

\theorem 2.110. For any plane $P$,

\item{(i)} for any polygon $U$ in $P$, there exists a polygon $V$ in $P$ such
that

\itemitem{(a)} $V$ is discrete,

\itemitem{(b)} $\conlines(V) \subseteq \conlines(U)$,

\itemitem{(c)} $V \finer U$,

\itemitem{(d)} $U = V$.

\smallskip

\item{(ii)} for any pointed polygon $U$ in $P$, where $\conlines(U)$ is
definite, there exists a pointed polygon $V$ in $P$ satisfying the
conditions~(a--d).

\indentedlayout{

\proof I shall prove part~(ii) first.

(ii)

Consider any plane $P$.

\ind Define an inductive hypothesis $P_m$, for any $m\from\Z^+$, stating that
the theorem holds for all $U$ with $m$ cells.

\ind $P_1$ holds immediately: choose $V \equiv U$.

\ind Consider any $m > 1$ such that $\forall i < m\ P_i$ holds.

\iind Consider any pointed polygon $U\equiv (C_1,\ldots C_m)$ in $P$, where
$\conlines(U)$ is definite.

\iiind Choose an arbitrary $i:\set{1,\ldots m-1}$.

\iiind Then $U = U_1 \cup U_2$, where $U_1 \equiv (C_1,\ldots C_i)$ and $U_2
\equiv (C_{i+1},\ldots C_m)$.

\iiind By $P_i$ and $P_{m-i}$, choose pointed polygons $V_1,V_2$ in $P$
satisfying conditions~(a--d) with respect to $U_1,U_2$ respectively.

\iiind By theorem~2.91(vii) $\compl{V_1} = \dcompl{V_1}$,

\iiind so
$$\eqqalign\quad{
U &= U_1 \cup U_2
= V_1 \cup V_2 &\text{by theorem~2.87(vi)} \cr
&= V_1 \cup (V_2 \cap \compl{V_1}) &\text{by theorem~2.91(ix)} \cr
&= V_1 \cup (V_2 \cap \dcompl{V_1})
&\text{by theorem~2.89(vi) and theorem~2.87(vi).} \cr
}$$

\iiind Now $\conlines(V_2) \cup \conlines(\dcompl{V_1}) =
\conlines(V_2) \cup \conlines(V_1) \subseteq \conlines(U_2) \cup \conlines(U_1)
= \conlines(U)$, and so is definite.

\iiind Hence by theorem~2.109 $V_2 \cap \dcompl{V_1}$ either equals a discrete
pointed polygon $V^*$ with $V^* \finer V_2, \dcompl{V_1}$ and $\conlines(V^*)
\subseteq \conlines(V_2) \cup \conlines(V_1)$, or is uninhabited.

\iiind Consider the case where $V_2 \cap \dcompl{V_1} = V^*$.

\iiiind Choose the polygon $V \equiv V_1 \cup V^*$, which is pointed since $V_1$
and $V^*$ are.

\iiiind Now $\disj(V_1,\dcompl{V_1})$,

\iiiind and $V^* = V_2 \cap \dcompl{V_1} \subseteq \dcompl{V_1}$,

\iiiind so by theorem~2.88(ii) $\disj(V_1,V^*)$,

\iiiind so by theorem~2.88(v) $V$ is discrete.

\iiiind Also $\conlines(V) = \conlines(V_1) \cup \conlines(V^*) \subseteq
\conlines(V_1) \cup \conlines(V_2) \subseteq \conlines(U_1) \cup \conlines(U_2)
= \conlines(U)$.

\iiiind By theorem~2.90(iv) $V_1 \finer U_1 \finer U$ and $V^* \finer V_2 \finer
U_2 \finer U$,

\iiiind so by theorem~2.90(v) $V \finer U$.

\iiiind Also
$$\eqqalign\quad{
U &= V_1 \cup (V_2 \cap \dcompl{V_1}) &\cr
&= V_1 \cup V^* \equiv V &\text{by theorem~2.87(vi).} \cr
}$$

\iiind This shows that, in the case where $V_2 \cap \dcompl{V_1} = V^*$, there
exists a pointed polygon $V$ satisfying conditions~(a--d).

\iiind Now consider the case where $V_2 \cap \dcompl{V_1}$ is uninhabited.

\iiiind Then choose the polygon $V \equiv V_1$, which is pointed and discrete.

\iiiind Also $\conlines(V) \subseteq \conlines(U_1) \subseteq \conlines(U)$,

\iiiind and $V \finer U_1 \finer U$,

\iiiind and $U = V_1 \cup (V_2 \cap \dcompl{V_1}) = V_1 \equiv V$.

\iiind This shows that, in the case where $V_2 \cap \dcompl{V_1}$ is
uninhabited, there exists a pointed polygon $V$ satisfying conditions~(a--d).

\iiind Thus in both cases there exists the required pointed polygon $V$.

\iind This proves $P_m$.

\ind This shows that $\forall m>1\ (\forall i<m\ P_i \imp P_m)$.

\ind Hence by induction $\forall m:\Z^+\ P_m$.

This proves part~(ii).

\medbreak

(i) is proved just like (ii), except that we omit the word \ic{pointed} and,
instead of applying theorem~2.109, we set $V^* \equiv V_2 \cap \dcompl{V_1}$,
which is discrete since $V_2$ and $\dcompl{V_1}$ are, and $V \equiv V_1 \cup
V^*$. \qed }

\defn For any plane $P$ and line $l \liesin P$, define the polygon $H_P(l)
\equiv (((l,a_1)),((l,a_2)))$, where $a_1,a_2 \from P$ are points (given by
theorem~1.4(ii) and theorem~2.17(i)) such that $a_1 \simapart_{lP} a_2$.

\theorem 2.111. For any pointed cell $C$ in a plane $P$, with vertices
$b_0,\ldots b_{n-1}$, and any line $l \liesin P$ such that $\forall i:\Z_n\ (b_i
\in l \OR b_i \out l)$, there is a discrete pointed polygon $U$ in $P$ such that

\item{(a)} $(C) = U$

\item{(b)} $U \finer H_P(l)$

\item{(c)} $\conlines(U) \subseteq \conlines(C) \cup (l)$.

\medskip\f
(This construction is called \i{dividing $C$ by $l$}.)

\indentedlayout{

\proof

Consider any such pointed cell $C$ and line $l$ in a plane $P$.

\ind By theorem~1.4(ii) and theorem~2.17(i) choose points $a_1,a_2 \from P$
such that $a_1 \simapart_{lP} a_2$.

\ind Define the halfplanes $X \equiv (l,a_1)$ and $\compl X \equiv (l,a_2)$,
giving $H_P(l) \equiv ((X),(\compl X))$.

\ind Exactly one of the five cases (a)--(e) in theorem~2.105 holds.

\ind Suppose case (a): $\forall i:\Z_n\ (b_i \in l \OR b_i \in \int_P X)$.

\iind Then by theorem~2.104 $C \subseteq (X)$.

\iind Choose the polygon $U \equiv (C)$, which is pointed and discrete.

\iind Then $U \finer ((X),(\compl X)) \equiv H_P(l)$ and $\conlines(U) =
\conlines(C)$.

\ind This constructs the desired $U$ in case~(a).

\ind We do similarly in case~(b): $\forall i:\Z_n\ (b_i \in l \OR b_i \in \int_P
\compl X)$.

\ind Suppose case~(c): $\exists i,j:\Z_n\ (i \ne j-1,j,j+1 \and b_i,b_j \in l)$.

\iind Choose such $i,j$.

\iind By theorem~2.101 $b_i,b_{i+1},\ldots b_j$ define a pointed cell
$C_1$, and $b_j,b_{j+1},\ldots b_i$ define a pointed cell $C_2$.

\iind Choose the polygon $U \equiv (C_1,C_2)$.

\iind Then $U$ is pointed and discrete, with $(C) = U$.

\iind Moreover $l = b_ib_j$,

\iind so $C_1 = C \cap (X_1) \subseteq (X_1)$ and $C_2 = C \cap (\compl{X_2})
\subseteq (\compl{X_2})$, where $X_1 \equiv (l,b_{i+1})$ and $X_2 \equiv
(l,b_{j+1})$.

\iind Note that $X_1 = X$ and $X_2 = \compl X$, or vice versa.

\iind So $U \finer ((X),(\compl X)) \equiv H_P(l)$.

\iind Also note that $\conlines(U) = \conlines(C) \cup (l)$.

\ind This constructs the desired $U$ in case~(c).

\ind Suppose case~(d): $\exists i,j:\Z_n\ (i \ne j,j+1 \and b_i \in l \and b_j
\simapart_{lP} b_{j+1})$.

\iind Choose such $i,j$.

\iind Choose a point $c \from l$ such that $\B(b_j,c,b_{j+1})$.

\iind By theorem~2.102 $c,b_i,b_{i+1},\ldots b_j$ define a pointed cell
$C_1$, and $c,b_{j+1},\ldots b_i$ define a pointed cell $C_2$.

\iind Choose the polygon $U \equiv (C_1,C_2)$.

\iind Then $U$ is pointed and discrete, with $(C) = U$.

\iind Moreover $l = b_ic$,

\iind so $C_1 = C \cap (X_1) \subseteq (X_1)$ and $C_2 = C \cap (\compl{X_2})
\subseteq (\compl{X_2})$, where $X_1 \equiv (l,b_{i+1})$ and $X_2 \equiv
(l,b_{j+1})$.

\iind Note that $X_1 = X$ and $X_2 = \compl X$, or vice versa.

\iind So $U \finer ((X),(\compl X)) \equiv H_P(l)$.

\iind Also note that $\conlines(U) = \conlines(C) \cup (l)$ (including $b_jc =
cb_{j+1} = b_jb_{j+1}$).

\ind This constructs the desired $U$ in case~(d).

\ind Suppose case~(e): $\exists i,j:\Z_n\ (i \ne j \and b_i \simapart_{lP}
b_{i+1} \and b_j \simapart_{lP} b_{j+1})$.

\iind Choose such $i,j$.

\iind Choose points $c,d \from l$ such that $\B(b_i,c,b_{i+1})$ and
$\B(b_j,d,b_{j+1})$.

\iind By theorem~2.103 $c,b_{i+1},b_{i+2},\ldots b_j,d$ define a pointed cell
$C_1$, and $d,b_{j+1},b_{j+2},\ldots b_i,c$ define a pointed cell $C_2$.

\iind Choose the polygon $U \equiv (C_1,C_2)$.

\iind Then $U$ is pointed and discrete, with $(C) = U$.

\iind Moreover $l = cd$,

\iind so $C_1 = C \cap (X_1) \subseteq (X_1)$ and $C_2 = C \cap (\compl{X_2})
\subseteq (\compl{X_2})$, where $X_1 \equiv (l,b_{i+1})$ and $X_2 \equiv
(l,b_{j+1})$.

\iind Note that $X_1 = X$ and $X_2 = \compl X$, or vice versa.

\iind So $U \finer ((X),(\compl X)) \equiv H_P(l)$.

\iind Also note that $\conlines(U) = \conlines(C) \cup (l)$ (including $b_ic =
cb_{i+1} = b_ib_{i+1}$ and $b_jd = db_{j+1} = b_jb_{j+1}$).

\ind This constructs the desired $U$ in case~(e).

\ind Thus the desired $U$ exists in all cases.

This proves the theorem. \qed }

\theorem 2.112. For any pointed polygon $U$ in a plane $P$, and any lines
$l_1,\ldots l_k \liesin P$, such that $\conlines(U) \cup (l_1,\ldots l_k)$ is
definite, there is a pointed polygon $V$ in $P$ such that

\item{(a)} $U = V$,

\item{(b)} $V \finer U$,

\item{(c)} $V \finer H_P(l_1), \ldots H_P(l_k)$,

\item{(d)} $\conlines(V) \subseteq \conlines(U) \cup (l_1,\ldots l_k)$,

\item{(e)} $V$ is discrete if $U$ is.

\medskip\f
(This construction is called \i{dividing $U$ by $l_1,\ldots l_k$}.)

\indentedlayout{

\proof

Consider any plane $P$.

\ind Define an inductive hypothesis $P_k$, for any $k:\Z^+$, as the statement of
the theorem, for any $k$ lines $l_1,\ldots l_k$.

\ind We first prove $P_1$.

\ind Consider any pointed polygon $U \equiv(C_1,\ldots C_n)$ in $P$, and any
line $l_1 \liesin P$, such that $\conlines(U) \cup (l_1)$ is definite.

\iind Consider any $i:\set{1,\ldots n}$ and any vertex $b$ of $C_i$.

\iiind Then $m \meets_b m'$, for two of the construction lines $m,m'$ of $C_i$.

\iiind If $\exists a\ a \in m,m',l_1$ then $b \in l_1$.

\iiind If $\forall a\ a \out m;m';l_1$ then $b \out l_1$.

\iiind Thus $b \in l_1 \OR b \out l_1$.

\iind This shows that, for any vertex $b$ of any of $C_1,\ldots C_n$, $b \in
l_1 \OR b \out l_1$.

\iind Apply theorem~2.111 to each of $C_1,\ldots C_n$ in turn, dividing each
one by $l_1$, to obtain pointed polygons $V_1,\ldots V_n$, respectively.

\iind Define $V \equiv V_1 \cup \cdots \cup V_n$, which is pointed since
$V_1,\ldots V_n$ are.

\iind Since $\bigwedge_{i=1}^n (C_i) = V_i$ it follows that $U = V$.

\iind Consider any cell $D$ of $V$.

\iiind Choose $i:\set{1,\ldots n}$ such that $D$ is a cell of $V_i$.

\iiind Then $(D) \subseteq V_i = (C_i)$,

\iiind so by theorem~2.85(xiii) $D \subseteq C_i$.

\iind This shows that $V \finer U$.

\iind Since $\bigwedge_{i=1}^n V_i \finer H_P(l_1)$ it
follows that $V \finer H_P(l_1)$.

\iind Since $\bigwedge_{i=1}^n \conlines(V_i) \subseteq \conlines(C_i)
\cup (l_1)$, it follows that $\conlines(V) \subseteq \conlines(U) \cup (l_1)$.

\iind Suppose $U$ is discrete.

\iiind Thus, for any unequal $i,j:\set{1,\ldots n}$, $\disj(C_i,C_j)$, so
$\disj(V_i,V_j)$.

\iiind Also, $V_1,\ldots V_n$ are discrete by theorem~2.111.

\iiind So by theorem~2.88(v) $V$ is discrete.

\iind This shows that $V$ is discrete if $U$ is.

\iind Thus $V$ satisfies the required conditions~(a--e).

\ind This proves $P_1$.

\ind Consider any $k:\Z^+$ such that $P_k$ holds.

\iind Consider any pointed polygon $U$ in $P$, and any lines $l_1,\ldots l_{k+1}
\liesin P$ such that $\conlines(U) \cup (l_1,\ldots l_{k+1})$ is definite.

\iiind Apply $P_k$ to divide $U$ by $l_1,\ldots l_k$, obtaining a pointed
polygon $V$ satisfying conditions~(a--e) with respect to $U$ and $l_1,\ldots
l_k$.

\iiind Then $\conlines(V) \subseteq \conlines(U) \cup (l_1,\ldots l_k)$,

\iiind and by hypothesis $\conlines(U) \cup (l_1,\ldots ,l_{k+1})$ is definite,

\iiind so we can apply $P_1$ to divide $V$ by $l_{k+1}$, obtaining a pointed
polygon $V'$ satisfying conditions~(a--e) with respect to $V$ and $l_{k+1}$.

\iiind Then $U = V = V'$.

\iiind Also $V' \finer V \finer U$.

\iiind Also $V' \finer V \finer H_P(l_1), \ldots H_P(l_k)$
and $V' \finer H_P(l_{k+1})$,

\iiind so $V' \finer H_P(l_1), \ldots H_P(l_{k+1})$.

\iiind Also $\conlines(V') \subseteq \conlines(V) \cup (l_{k+1}) \subseteq
\conlines(U) \cup (l_1,\ldots l_k,l_{k+1})$.

\iiind If $U$ is discrete then so is $V$, and hence so is $V'$.

\iiind Thus $V'$ satisfies the required conditions~(a--e) (with respect to $U$
and $l_1,\ldots l_{k+1}$).

\iind This proves $P_{k+1}$.

\ind This shows that $\forall k:\Z^+\, (P_k \imp P_{k+1})$.

\ind Hence by induction $\forall k:\Z^+\, P_k$.

This proves the theorem. \qed }

\theorem 2.113. For any polygons $U \equiv (C_1,\ldots C_m)$ and $V \equiv
(D_1,\ldots D_n)$ in a plane $P$,

\item{(i)} if $U \finer H_P(l)$ for every construction line $l$ of $V$ then

\itemitem{(a)} $\forall i\, \bigl( \exists j\ C_i \subseteq D_j \OR
\forall j\ \disj(C_i,D_j) \bigr)$

\itemitem{(b)} $U \subseteq V \imp U \finer V$;

\smallskip

\item{(ii)} if $\forall i\, \bigl( \exists j\ C_i \subseteq D_j \OR \forall j\
\disj(C_i,D_j) \bigr)$ and $V \subseteq U$ and $\disc(V)$ and $\forall j\
\inhab(D_j)$ then $\forall j\ \exists i\ C_i \subseteq D_j$,

\medskip\f
where the variable $i$ ranges over $\set{1,\ldots m}$ and the variable $j$
ranges over $\set{1,\ldots n}$.

\indentedlayout{

\proof

Consider any polygons $U \equiv (C_1,\ldots C_m)$ and $V \equiv (D_1,\ldots
D_n)$ in a plane $P$.

\ind (i) Suppose $U \finer H_P(l)$ for every construction line $l$ of $V$.

\iind (a)

\iind Consider any $i:\set{1,\ldots m}$.

\iiind Consider any $j:\set{1,\ldots n}$.

\iiiind Then $D_j \equiv (X_1,\ldots X_p)$, for some halfplanes $X_1,\ldots
X_p$.

\iiiind For each $k:\set{1,\ldots p}$, we have $U \finer (X_k,\compl{X_k})$,
so $C_i \subseteq (X_k) \OR C_i \subseteq (\compl{X_k})$.

\iiiind Hence $\forall k:\set{1,\ldots p}\ C_i \subseteq (X_k) \OR
\exists k:\set{1,\ldots p}\ C_i \subseteq (\compl{X_k})$,

\iiiind i.e., $C_i \subseteq D_j \OR \disj(C_i,D_j)$.

\iiind This shows that $\forall j\ (C_i \subseteq D_j \OR \disj(C_i,D_j))$,

\iiind so $\exists j\ C_i \subseteq D_j \OR \forall j\ \disj(C_i,D_j)$.

\iind This shows that $\forall i\, \bigl( \exists j\ C_i \subseteq D_j \OR
\forall j\ \disj(C_i,D_j) \bigr)$.

\medbreak

\iind (b)

\iind Suppose $U \subseteq V$.

\iiind Consider any $i:\set{1,\ldots m}$.

\iiiind Suppose $\forall j\ \disj(C_i,D_j)$.

\iiiiind Consider any point $c \from \int_P C_i$.

\iiiiiind Then $c \in \int_P U$,

\iiiiiind so since $U \subseteq V$ choose a point $d \from \int_P C_i$ such that
$d \in \int_P V$.

\iiiiiind Choose $j:\set{1,\ldots n}$ such that $d \in \int_P D_j$.

\iiiiiind But this contradicts $\disj(C_i,D_j)$.

\iiiiind This shows that $\NOT \exists c\ c \in \int_P C_i$, i.e., $C_i$ is
uninhabited.

\iiiiind Choose an arbitrary $j:\set{1,\ldots n}$.

\iiiiind Then $C_i \subseteq D_j$.

\iiiiind Thus $\exists j\ C_i \subseteq D_j$.

\iiiind This shows that $\forall j\ \disj(C_i,D_j) \imp
\exists j\ C_i \subseteq D_j$.

\iiiind Part~(a) gives $\exists j\ C_i \subseteq D_j \OR
\forall j\ \disj(C_i,D_j)$,

\iiiind so in any case $\exists j\ C_i \subseteq D_j$.

\iiind This shows that $\forall i\ \exists j\ C_i \subseteq D_j$,
i.e., $U \finer V$.

\iind This shows that $U \subseteq V \imp U \finer V$.

\ind This proves part~(i).

\medbreak

\ind (ii)

\ind Suppose $\forall i\, \bigl( \exists j\ C_i \subseteq D_j \OR
\forall j\ \disj(C_i,D_j) \bigr)$ and $V \subseteq U$ and $\disc(V)$ and
$\forall j\ \inhab(D_j)$.

\iind Consider any $j:\set{1,\ldots n}$.

\iiind Since $D_j$ is inhabited choose a point $c \in \int_P D_j$.

\iiind Then $c \in \int_P V$, so since $V \subseteq U$ choose a point $d \in
\int_P D_j$ such that $d \in \int_P U$.

\iiind Choose $i:\set{1,\ldots m}$ such that $d \in \int_P C_i$.

\iiind Then $\NOT \disj(C_i,D_j)$, so choose $j':\set{1,\ldots n}$ such that
$C_i \subseteq D_{j'}$.

\iiind Then $d \in \int_P D_{j'}$,

\iiind so since $V$ is discrete we must have $j=j'$.

\iiind Thus $C_i \subseteq D_j$,

\iiind so $\exists i\ C_i \subseteq D_j$.

\iind This shows that $\forall j\ \exists i\ C_i \subseteq D_j$.

\ind This proves part~(ii).

This proves the theorem. \qed }

\subhead{2.11. The order topology}

\defn The \i{order topology} on a plane $P$ is defined as follows: a
set $S \subseteq points(P)$ is \i{open} iff
$$ \forall a:S\ \exists C:\cell(P)\ (a \in \int_P C \and \forall b\from
\int_P C\ b:S) $$
iff
$$ \forall a:S\ \exists^\text{cl} c,d,e\from P\ (a \in \int_P \tricell cde
\and \forall b\from\int_P \tricell cde\ b:S). $$
Thus the cells of $P$ (or rather their interiors) are a basis for the topology,
as are the triangular cells. It follows that the halfplanes of $P$ (or rather
their interiors) are a subbasis.

\theorem 2.114.

\item{(i)} The two conditions for an open set are equivalent.

\item{(ii)} This is a topology on $points(P)$.

\indentedlayout{

\proof

(i)

Consider any set $S \subseteq points(P)$.

\ind Suppose $\forall a:S\ \exists C:\cell(P)\ (a \in \int_P C \and \forall
b\from \int_P C\ b:S)$.

\iind Consider any point $a:S$.

\iiind Choose a cell $C$ in $P$ such that $a \in \int_P C$ and $\forall b\from
\int_P C\ b:S$.

\iiind By theorem~2.79(xi) choose contralinear points $c,d,e\from P$ such
that $a \in \int_P \tricell cde$ and $\tricell cde \subseteq C$.

\iiind Then, for all $b\from\int_P \tricell cde$, $b \in \int_P C$, so $b:S$.

\iiind Thus $\exists^\text{cl} c,d,e\from P\ (a \in \int_P \tricell cde \and
\forall b\from\int_P \tricell cde\ b:S)$.

\iind This shows that $\forall a:S\ \exists^\text{cl} c,d,e\from P\ (a \in
\int_P \tricell cde \and \forall b\from\int_P \tricell cde\ b:S)$.

\ind This shows that if $\forall a:S\ \exists C:\cell(P)\ (a \in \int_P C \and
\forall b\from \int_P C\ b:S)$ then $\forall a:S\ \exists^\text{cl} c,d,e\from
P\ (a \in \int_P \tricell cde \and \forall b\from\int_P \tricell cde\ b:S)$.

\ind The converse is immediate.

This shows that the two conditions are equivalent.

\medbreak

(ii)

It is immediate that $\emptyset$ is open.

Consider any point $a\from P$.

\ind By theorem~1.10(iv) choose a line $l \liesin P$ such that $a \out l$.

\ind Choose the cell $C \equiv ((l,a))$ in $P$.

\ind Then $a \in \int_P C$ and $\forall b\from\int_P C\ b \in P$.

This shows that $points(P)$ is open.

Consider any set $\Cal S$ of open sets.

\ind Consider any point $a:\bigcup\Cal S$.

\iind Choose a set $S:\Cal S$ such that $a:S$.

\iind Since $S$ is open choose a cell $C$ in $P$ such that $a \in \int_P C$
and $\forall b\from\int_P C\ b:S$.

\iind Then $\forall b\from\int_P C\ b:\bigcup\Cal S$.

\iind Thus $\exists C:\cell(P)\ (a \in \int_P C \and
\forall b\from\int_P C\ b:\bigcup\Cal S)$.

\ind This shows that $\forall a:\bigcup\Cal S\ \exists C:\cell(P)\ (a \in
\int_P C \and \forall b\from\int_P C\ b:\bigcup\Cal S)$,

\ind i.e., $\bigcup\Cal S$ is open.

This shows that the union of any set of open sets is open.

Consider any open sets $S,T$.

\ind Consider any point $a:S\cap T$.

\iind Then $a:S,T$,

\iind so choose cells $C,D$ in $P$ such that $a \in \int_P C$ and $\forall
b\from\int_P C\ b:S$ and $a \in \int_P D$ and $\forall b\from\int_P D\ b:T$.

\iind Then $a \in \int_P C \cap D$,

\iind and, for any point $b\from\int_P C\cap D$, we have $b \in \int_P C$ and
$b\in \int_P D$, so $b:S,T$, so $b:S \cap T$.

\iind Thus $\forall b\from\int_P C\cap D\ b:S\cap T$.

\iind So $\exists E:\cell(P)\ (a \in \int_P E \and
\forall b\from\int_P E\ b:S\cap T)$.

\ind This shows that $\forall a:S\cap T\ \exists E:\cell(P)\ (a \in \int_P E
\and \forall b\from\int_P E\ b:S\cap T)$,

\ind i.e., $S \cap T$ is open.

This shows that the intersection of any two open sets is open.

Hence this is a topology. \qed }

\theorem 2.115. Any subset of $points(P)$ that is open in the order topology
on $P$ is open in the apartness topology on $points(P)$ (see \S0.3).

\indentedlayout{

\proof

Consider any set $S\subseteq points(P)$ that is open in the order topology on
$P$.

\ind Consider any point $a:S$ and any point $b\from P$.

\iind Choose a cell $C$ in $P$ such that $a \in \int_P C$ and $\forall
b\from\int_P C\ b:S$.

\iind By theorem~2.72(iv) $a \apart b \OR b \in \int_P C$,

\iind so $a \apart b \OR b:S$.

\ind This shows that $\forall a:S\ \forall b\from P\ (a \apart b \OR b:S)$,

\ind i.e., $S$ is open in the apartness topology on $points(P)$.

This shows that any set of points open in the order topology on $P$ is open in
the apartness topology on $points(P)$. \qed }

\theorem 2.116. For any plane $P$, sets of the following forms are open in the
order topology on $P$:

\item{(i)} $\comp{a \from P}{a \out l}$, for any line $l \liesin P$;

\item{(ii)} $\comp{a\from P}{a \in \int_P C}$ and
$\comp{a\from P}{a \in \ext_P C}$, for any cell $C$ in $P$;

\item{(iii)} $\comp{a\from P}{a \in \int_P U}$ and
$\comp{a\from P}{a \in \ext_P U}$, for any polygon $U$ in $P$.

\indentedlayout{

\proof

Consider any plane $P$.

\ind (i)

\ind Consider any line $l \liesin P$.

\iind Define the set $S \equiv \comp{a \from P}{a \out l}$.

\iind Consider any point $a:S$.

\iiind Then $a \in P$ and $a \out l$,

\iiind so choose the cell $C \equiv ((l,a))$ in $P$.

\iiind Then $a \in \int_P C$,

\iiind and, for all points $b\from \int_P C$, $b \out l$, so $b:S$.

\iiind Thus $\exists C:\cell(P)\ (a \in \int_P C \and \forall b\from\int_P C\
b:S)$.

\iind This shows that $\forall a:S\ \exists C:\cell(P)\ (a \in \int_P C \and
\forall b\from\int_P C\ b:S)$,

\iind i.e., $S$ is open.

\ind This proves part~(i).

\medbreak

\ind (ii)

\ind $\comp{a\from P}{a \in \int_P C}$ is open by definition;

\ind $\comp{a\from P}{a \in \ext_P C}$ is open by theorem~2.72(xii).

\medbreak

\ind (iii)

\ind For any polygon $U \equiv (C_1,\ldots C_m)$,

\ind $\comp{a\from P}{a \in \int_P U} = \bigcup_{i=1}^m \comp{a\from P}{a \in
\int_P C_i}$ is open;

\ind $\comp{a\from P}{a \in \ext_P U}$ is open by theorem~2.85(xi).

This proves the theorem. \qed }

\subhead{2.12. Triple models}
In this section we consider a triple model of incidence-order geometry,
$\IOG(\Cal R)\equiv\iogeom{_0}$, based on any substantial ordered division
algebra $\Cal R$, as defined in \S0.13; \ic{point}, \ic{line} and \ic{plane}
mean element of $\P_0$, element of $\L_0$, and element of $\Pl_0$, respectively;
we usually drop the $0$ subscripts on $\out_0, \in_0, \B_0$. Variables denote
points, lines and planes in the usual way.

\theorem 2.117. For any substantial ordered division algebra $\Cal R$, the
triple model $\IOG(\Cal R)\equiv\iogeom{_0}$ is an incidence-order geometry.

\indentedlayout{

\proof Theorem~1.22 tells us that $\IG(\Cal R)\equiv\igeom{_0}$ is an incidence
geometry, so we only need to verify the order axioms 2.1--2.9.

\medbreak
\i{Axiom 2.1.}

Consider any points $a,b,c$ such that $\B(a,b,c)$.

\ind Thus $a-b \isosense b-c$, so $a-b, b-c \apart \0$.

\ind Choose $t > 0$ such that $t(a-b) = b-c$.

\ind Then $a-c = (t+1)(a-b) \apart \0$.

\ind Thus $\,\apart\!(a,b,c)$.

This shows that $\forall a,b,c\ (\B(a,b,c) \imp \,\apart\!(a,b,c))$.

\medbreak
\i{Axiom 2.2.}

Consider any points $a,b,c$ such that $\B(a,b,c)$.

\ind Thus $a-b \isosense b-c$ and by axiom~2.1 $a \apart b$.

\ind Choose $t > 0$ such that $t(a-b) = b-c$.

\ind Then $c-a = (t+1)(b-a)$,

\ind so $c-a \propto b-a$,

\ind so $c \in ab$.

\ind Thus $\exists l\ a,b,c \in l$.

This shows that $\forall a,b,c\ (\B(a,b,c) \imp \exists l\ a,b,c \in l)$.

\medbreak
\i{Axiom 2.3.}

Consider any points $a,b,c$ such that $\B(a,b,c)$.

\ind This means that $a-b \isosense b-c$,

\ind so $a-b,\, b-c \apart \0$ and by theorem~0.47(ii,vi) $c-b \isosense b-a$,

\ind so $\B(c,b,a)$.

This shows that $\forall a,b,c\ (\B(a,b,c) \imp \B(c,b,a))$.

\medbreak
\i{Axiom 2.4.}

Consider any separate points $a,c$.

\ind Choose the point $b \equiv \frac12(a+c)$.

\ind Then $a-b = b-c = \frac12(a-c) \apart \0$,

\ind so $a-b \isosense b-c$,

\ind so $\B(a,b,c)$.

This shows that $\forall^\# a,c\ \exists b\ \B(a,b,c)$.

\medbreak
\i{Axiom 2.5.}

Consider any separate points $a,b$.

\ind Choose the point $c \equiv 2b-a$.

\ind Then $\0 \apart a-b = b-c$,

\ind so $a-b \isosense b-c$,

\ind so $\B(a,b,c)$.

This shows that $\forall^\# a,b\ \exists c\ \B(a,b,c)$.

\medbreak
\i{Axiom 2.6.}

Consider any line $l$ and any separate points $a,b,c\from l$.

\ind By theorem~0.60(iii) $a-b \propto b-c$,

\ind so since $a \apart b$ choose $t:\R$ such that $t(a-b) = b-c$.

\ind Since $b \apart c$ theorem~0.42(iii) gives $t \apart 0$.

\ind Similarly $(t+1)(a-b) = a-c \apart \0$,

\ind so $t+1 \apart 0$.

\ind Thus $t < -1 \OR -1 < t < 0 \OR 0 < t$.

\ind If $0 < t$ then $a-b \isosense b-c$, so $\B(a,b,c)$.

\ind Suppose $-1 < t < 0$.

\iind Now $-t(c-a) = t(a-b)+t(b-c) = (t+1)(b-c)$,

\iind so $c-a = -(1+t\inv)(b-c)$, where $-(1+t\inv) > 0$,

\iind so $b-c \isosense c-a$,

\iind so $\B(b,c,a)$.

\ind This shows that $-1 < t < 0 \imp \B(b,c,a)$.

\ind Suppose $t < -1$.

\iind Then $-(t+1)(a-b) = c-a$, where $-(t+1) > 0$,

\iind so $c-a \isosense a-b$,

\iind so $\B(c,a,b)$.

\ind This shows that $t < -1 \imp \B(c,a,b)$.

\ind Thus $\B(a,b,c) \OR \B(b,c,a) \OR \B(c,a,b)$.

This shows that $\forall l\ \forall^\# a,b,c\from l\ (\B(a,b,c) \OR \B(b,c,a)
\OR \B(c,a,b))$.

\medbreak
\i{Axiom 2.7.}

Consider any points $a,b,c,d$ such that $\B(a,b,c)$ and $\B(b,c,d)$.

\ind Then $a-b \isosense b-c$ and $b-c \isosense c-d$,

\ind so choose $s,t>0$ such that $s(a-b) = b-c$ and $t(b-c) = c-d$.

\ind Then $(ts+s)(a-b) = (c-d)+(b-c) = b-d$, where $ts+s > 0$,

\ind and $a-b \apart \0$,

\ind so $a-b \isosense b-d$,

\ind so $\B(a,b,d)$.

This shows that $\forall a,b,c,d\ (\B(a,b,c) \and \B(b,c,d) \imp \B(a,b,d))$.

\medbreak
\i{Axiom 2.8.}

Consider any plane $P$ and any points $a,b,c\out P$ such that $\exists d\from P\
\B(a,d,b)$.

\ind Choose a point $d\from P$ such that $\B(a,d,b)$.

\ind Define the triple $p \equiv (P_1,P_2,P_3)$.

\ind Then $a \cdot p,\, b \cdot p,\, c\cdot p \apart P_4$ and $d \cdot p = P_4$.

\ind By theorem~0.62(iv,v) we may exclude the case $a \cdot p,\, b \cdot p <
P_4$ and the case $a \cdot p,\, b \cdot p > P_4$,

\ind so $a \cdot p < P_4 < b \cdot p \OR b \cdot p < P_4 < a \cdot p$.

\ind Suppose $a \cdot p < P_4 < b \cdot p$.

\iind Now $c \cdot p > P_4 \OR c \cdot p < P_4$.

\iind Suppose $P_4 < c \cdot p$.

\iiind Then by theorem~0.62(ii) choose a point $e$ such that $\B(a,e,c)$ and
$e \cdot p = P_4$.

\iiind Then $e \in P$.

\iiind Thus $\exists e\from P\ \B(a,e,c)$.

\iind This shows that $P_4 < c \cdot p \imp \exists e\from P\ \B(a,e,c)$.

\iind Suppose $c \cdot p < P_4$.

\iiind Then by theorem~0.62(ii) choose a point $f$ such that $\B(c,f,b)$ and
$f \cdot p = P_4$.

\iiind Then $f \in P$.

\iiind Thus $\exists f\from P\ \B(c,f,b)$.

\iind This shows that $c \cdot p < P_4 \imp \exists f\from P\ \B(c,f,b)$.

\iind Thus $\exists e\from P\ \B(a,e,c) \OR \exists f\from P\ \B(c,f,b)$.

\ind This shows that $a \cdot p < P_4 < b \cdot p \imp \exists e\from P\
\B(a,e,c) \OR \exists f\from P\ \B(c,f,b)$.

\ind The same conclusion follows from the other case, $b \cdot p < P_4 < a
\cdot p$.

\ind Thus in either case $\exists e\from P\ \B(a,e,c) \OR \exists f\from P\
\B(c,f,b)$.

This shows that $\forall P\ \forall a,b,c\out P\ (\exists d\from P\ \B(a,d,b)
\imp \exists e\from P\ \B(a,e,c) \OR \exists f\from P\ \B(c,f,b))$.

\medbreak
\i{Axiom 2.9.}

Consider any plane $P$ and any points $a,b,c,d,e,f$ such that $\B(a,d,b)$,
$\B(a,e,c)$, $\B(c,f,b)$ and $a,b,c \out P$.

\ind Defining $p \equiv (P_1,P_2,P_3)$, we have $a \cdot p,\, b \cdot p,\,
c \cdot p \apart P_4$.

\ind Then $a \cdot p,\, b \cdot p < P_4 \OR a \cdot p,\, b \cdot p > P_4
\OR b \cdot p,\, c \cdot p < P_4 \OR b \cdot p,\, c \cdot p > P_4
\OR c \cdot p,\, a \cdot p < P_4 \OR c \cdot p,\, a \cdot p > P_4$.

\ind Suppose $a \cdot p,\, b \cdot p < P_4$.

\iind Then by theorem~0.62(v) $d \cdot p < P_4$,

\iind so $d \out P$.

\ind This shows that $a \cdot p,\, b \cdot p < P_4 \imp d \out P$.

\ind Similarly $a \cdot p,\, b \cdot p > P_4 \imp d \out P$,

\ind and $a \cdot p,\, c \cdot p < P_4$ and $a \cdot p,\, c \cdot p > P_4$
each imply $e \out P$,

\ind and $c \cdot p,\, b \cdot p < P_4$ and $c \cdot p,\, b \cdot p > P_4$
each imply $f \out P$.

\ind Hence in all six cases $d;e;f \out P$.

This shows that $\forall P\ \forall a,b,c,d,e,f\ (\B(a,d,b) \and \B(a,e,c) \and
\B(c,f,b) \and a,b,c \out P \imp d;e;f \out P)$.

\medbreak
This completes the proof that $\IOG(\Cal R)$ is an incidence-order geometry.
\qed }

\theorem 2.118. In $\IOG(\Cal R)$,

\item{(i)} $\forall a,b,c\ (a \sim_c b \iff a-c \isosense b-c)$

\item{(ii)} $\forall l\ \forall a,b,c,d\from l\ (\T(a,b,c,d) \iff a-b \isosense
c-d)$

\indentedlayout{

\proof

(i)

Consider any points $a,b,c$.

\ind Suppose $a \sim_c b$.

\iind Choose a point $d$ such that $\B(d,c,a)$ and $\B(d,c,b)$.

\iind Thus $d-c \isosense c-a,\ c-b$ and $c \apart d,a,b$,

\iind so $c-a \isosense c-b$,

\iind so by theorem~0.47(vi) $a-c \isosense b-c$.

\ind This shows that $a \sim_c b \imp a-c \isosense b-c$.

\ind Conversely suppose $a-c \isosense b-c$.

\iind Choose the point $d \equiv 2c-a$.

\iind Then $d-c = c-a \apart \0$,

\iind so by theorem~0.47(vi) $d-c \isosense c-a \isosense c-b$,

\iind so $\B(d,c,a)$ and $\B(d,c,b)$,

\iind so $a \sim_c b$.

\ind This shows that $a-c \isosense b-c \imp a \sim_c b$.

This shows that $\forall a,b,c\ (a \sim_c b \iff a-c \isosense b-c)$.

\medbreak

(ii)

Consider any line $l$ and any points $a,b,c,d\from l$.

\ind Suppose $\T(a,b,c,d)$.

\iind By theorem~2.27(i) $a \apart b$ and $c \apart d$.

\iind Choose points $e,f$ such that $\B(e,a,b)$ and $\B(a,b,f)$ and $\B(e,c,d)$
and $\B(c,d,f)$.

\iind Thus $e-a \isosense a-b$ and $a-b \isosense b-f$ and $e-c \isosense c-d$
and $c-d \isosense d-f$.

\iind Since $e-a \isosense a-b$ and $a-b \isosense a-b$ and $b-f \isosense
a-b$, adding these using theorem~0.47(v) gives $e-f \isosense a-b$.

\iind Similarly $e-f \isosense c-d$.

\iind Then $a-b \isosense c-d$.

\ind This shows that $\T(a,b,c,d) \imp a-b \isosense c-d$.

\ind Conversely suppose $a-b \isosense c-d$.

\iind By theorem~2.11 choose points $e,f\from l$ such that $\B(e,a,f)$ and
$\B(e,b,f)$ and $\B(e,c,f)$ and $\B(e,d,f)$.

\iind Note that $a-b,\ c-d, \, e-f,\, e-a,\, b-f \apart \0$.

\iind By theorem~0.60(iii) $a-b \propto e-f$,

\iind so by theorem~0.47(iv) $a-b \isosense e-f \OR a-b \isosense f-e$.

\iind Suppose $a-b \isosense e-f$.

\iiind Then $c-d \isosense e-f$.

\iiind We also have $e-a \isosense a-f$ and $e-b \isosense b-f$.

\iiind Since $e-a \isosense a-f$ and $e-a \isosense e-a$, adding using
theorem~0.47(v) gives $e-a \isosense e-f$,

\iiind so $e-a \isosense e-f \isosense a-b$,

\iiind so $\B(e,a,b)$.

\iiind Since $e-b \isosense b-f$ and $b-f \isosense b-f$, adding using
theorem~0.47(v) gives $e-f \isosense b-f$,

\iiind so $a-b \isosense e-f \isosense b-f$,

\iiind so $\B(a,b,f)$.

\iiind Similarly $\B(e,c,d)$ and $\B(c,d,f)$.

\iiind Thus $\T(a,b,c,d)$.

\iind This shows that $a-b \isosense e-f \imp \T(a,b,c,d)$.

\iind Similarly $a-b \isosense f-e \imp \T(a,b,c,d)$.

\iind Thus in both cases $\T(a,b,c,d)$.

\ind This shows that $a-b \isosense c-d \imp \T(a,b,c,d)$.

This shows that $\forall l\ \forall a,b,c,d\from l\ (\T(a,b,c,d) \iff a-b
\isosense c-d)$. \qed }

\theorem 2.119. In $\IOG(\Cal R)$,

\item{(i)} $\forall l\equiv(a,b)\ \forall m\equiv(c,d)\ (l \parallel m \iff
b-a \propto d-c \and b-a \propapart c-a)$

\item{(ii)} $\forall P\ \forall l\equiv(a,b)\ (P \parallel l \iff
a \cdot (P_1,P_2,P_3) = b \cdot (P_1,P_2,P_3) \apart P_4)$

\item{(iii)} $\forall P,Q\ (P \parallel Q \iff (P_1,P_2,P_3) \propfrom
(Q_1,Q_2,Q_3) \and P \propfromapart Q)$

\indentedlayout{

\proof

(i)

Consider any lines $l\equiv(a,b)$ and $m\equiv(c,d)$.

\ind Suppose $l \parallel m$.

\iind Choose a plane $P$ such that $l,m \liesin P$.

\iind Define the triple $p \equiv (P_1,P_2,P_3) \apart \0$.

\iind Then $a,b,c,d \in P$, i.e., $a\cdot p, b\cdot p, c\cdot p, d\cdot p =
P_4$,

\iind and by theorem~2.33(ii) $\NOT\; l \meets m$,

\iind so by theorem~1.24(i) $b-a \propto d-c$.

\iind Since $l \parallel m$ we have $c \out l$, i.e., $b-a \propapart c-a$.

\ind This shows that $l \parallel m \imp b-a \propto d-c \and b-a \propapart
c-a$.

\ind Conversely suppose $b-a \propto d-c$ and $b-a \propapart c-a$.

\iind Then $c \out l$,

\iind so $l \apart m$,

\iind and by theorem~1.11(i) choose the plane $P \equiv (p,P_4)$ such that $c
\in P$ and $l \liesin P$.

\iind Then $a,b \in P$, so $a \cdot p,\, b \cdot p = P_4$,

\iind so $(b-a) \cdot p = 0$,

\iind so, since $b-a \apart \0$, theorem~0.49(vi) gives $(d-c) \cdot p = 0$,

\iind so $d \cdot p = c \cdot p = P_4$,

\iind i.e., $d \in P$,

\iind so $m \liesin P$.

\iind By theorem~1.24(i) $\NOT\; l \meets m$,

\iind so by theorem~2.33(iii) $l \parallel m$.

\ind This shows that $b-a \propto d-c \and b-a \propapart c-a \imp l \parallel
m$.

This shows that $\forall l\equiv(a,b)\ \forall m\equiv(c,d)\ (l \parallel m \iff
b-a \propto d-c \and b-a \propapart c-a)$.

\medbreak

(ii)

Consider any plane $P$ and any line $l\equiv(a,b)$.

\ind Define the triple $p \equiv (P_1,P_2,P_3)$.

\ind Suppose $P \parallel l$.

\iind By theorem~2.35(i) $\NOT\; P \meets l$,

\iind so by theorem~1.24(ii) $(b-a) \cdot p = 0$,

\iind so $a \cdot p = b \cdot p$.

\iind Since $b \in l$ we have $b \out P$, so $b \cdot p \apart P_4$.

\ind This shows that $P \parallel l \imp a \cdot p = b \cdot p \apart P_4$.

\ind Conversely suppose $a \cdot p = b \cdot p \apart P_4$.

\iind Consider any point $c \in l$.

\iiind Then $c-a \propto b-a$,

\iiind so since $b-a \apart \0$ and $(b-a) \cdot p = 0$ theorem~0.49(vi) gives
$(c-a) \cdot p = 0$,

\iiind so $c \cdot p = a \cdot p \apart P_4$,

\iiind so $c \out P$.

\iind This shows that $\forall c\from l\ c \out P$,

\iind so $P \parallel l$.

\ind This shows that $a \cdot p = b \cdot p \apart P_4 \imp P \parallel l$.

This shows that $\forall P\ \forall l\equiv(a,b)\ (P \parallel l \iff a \cdot
(P_1,P_2,P_3) = b \cdot (P_1,P_2,P_3) \apart P_4)$.

\medbreak

(iii)

Consider any planes $P,Q$.

\ind Suppose $P \parallel Q$.

\iind By theorem~2.31(ii) $\NOT\; P \meets Q$,

\iind so by theorem~1.24(iii) $(P_1,P_2,P_3) \propfrom (Q_1,Q_2,Q_3)$.

\iind By axiom~1.7 choose a point $a \in P$.

\iind Then $a \out Q$, so $P \apart Q$ as planes, which means $P \propfromapart
Q$ as quadruples.

\ind This shows that $P \parallel Q \imp (P_1,P_2,P_3) \propfrom (Q_1,Q_2,Q_3)
\and P \propfromapart Q$.

\ind Conversely suppose $(P_1,P_2,P_3) \propfrom (Q_1,Q_2,Q_3)$ and $P
\propfromapart Q$.

\iind This means $P \apart Q$ as planes,

\iind but by theorem~1.24(iii) $\NOT\; P \meets Q$,

\iind so by theorem~2.31(iii) $P \parallel Q$.

\ind This shows that $(P_1,P_2,P_3) \propfrom (Q_1,Q_2,Q_3) \and P
\propfromapart Q \imp P \parallel Q$.

This shows that $\forall P,Q\ (P \parallel Q \iff (P_1,P_2,P_3) \propto
(Q_1,Q_2,Q_3) \and P \propapart Q)$. \qed }

\theorem 2.120. In $\IOG(\Cal R)$, $\forall a,b,c\ (c \out \seg ab \iff \exists
p\ c \cdot p > a \cdot p,\, b \cdot p)$

\indentedlayout{

\proof

Consider any points $a,b,c$.

\ind Suppose $c \out \seg ab$.

\iind Choose a plane $P$ such that $c \simapart_P a,b$.

\iind Choose points $d,e\from P$ such that $\B(c,d,a)$ and $\B(c,e,b)$.

\iind Then $d \cdot p,\, e \cdot p = P_4$ and $c \cdot p,\, a \cdot p,\, b \cdot
p \apart P_4$, where $p \equiv (P_1,P_2,P_3)$.

\iind By theorem~0.62(iii) $c \cdot p < P_4 \iff P_4 < a \cdot p$ and $c \cdot
p < P_4 \iff P_4 < b \cdot p$.

\iind Thus $c \cdot p < P_4 < a \cdot p,\, b \cdot p \OR c \cdot p > P_4 > a
\cdot p,\, b \cdot p$,

\iind so $c \cdot (-p) > a \cdot (-p),\, b \cdot (-p) \OR c \cdot p > a \cdot
p,\, b \cdot p$,

\iind so $\exists p\ c \cdot p > a \cdot p,\, b \cdot p$.

\ind This shows that $c \out \seg ab \imp \exists p\ c \cdot p > a \cdot p,\, b
\cdot p$.

\ind Conversely suppose $\exists p\ c \cdot p > a \cdot p,\, b \cdot p$.

\iind Choose such a triple $p$.

\iind Then $(c-a) \cdot p > 0$,

\iind so by theorem~0.48(v) $p \apart \0$.

\iind By theorem~0.10(iii) choose $x:\R$ such that $c \cdot p > x > a \cdot
p,\, b\cdot p$,

\iind and define the plane $P \equiv (p_1,p_2,p_3,x)$.

\iind By theorem~0.62(ii) choose points $d,e$ such that $\B(a,d,c)$ and
$d \cdot p = x$ and $\B(b,e,c)$ and $e \cdot p = x$.

\iind Then $c,a,b \out P$ and $d,e \in P$,

\iind so $c \simapart_P a,b$.

\iind Thus $\exists P\ c \simapart_P a,b$,

\iind i.e., $c \out \seg ab$.

\ind This shows that $\exists p\ c\cdot p > a\cdot p,\, b\cdot p \imp c \out
\seg ab$.

This shows that $\forall a,b,c\ (c \out \seg ab \iff \exists p\ c \cdot p > a
\cdot p,\, b \cdot p)$. \qed }

\newpage

\ifx\globalsisloaded\relax\else
\let\globalsisloaded=\relax\fi

\def\runninghead{\S3: Euclidean incidence-order geometries}

\head{Chapter 3: Euclidean Incidence-Order Geometries}

\bigbreak\f
\S3.1. The axioms of parallels

\f
\S3.2. Consequences of the axioms of parallels

\f
\S3.3. Desargues' theorem

\f
\S3.4. Vectors and proportion

\f
\S3.5. Vector ratios

\f
\S3.6. Directed vector ratios

\f
\S3.7. Coordinate functions on lines and planes

\f
\S3.8. Coordinate frames, projections and coordinate functions

\f
\S3.9. Triple models

\subhead{3.1. The axioms of parallels}
In this chapter we add the parallels axioms to incidence-order geometry, giving
affine geometry in its full strength, including vectors and coordinate systems.
In affine geometry two parallel vectors can be compared in length, but two
nonparallel vectors are not comparable. Given a Euclidean incidence-order
geometry we can define a number system of \ic{directed vector ratios}, having
all the properties of an ordered field except commutativity of multiplication.
Desargues' theorem is the key to all this.

\defn An incidence geometry $\igeom{}$ or incidence-order geometry $\iogeom{}$
is \i{Euclidean} iff it satisfies the following axioms.

\smallskip

3.1 $\forall l\ \forall a\!\out\!l\ \exists m\ (a \in m \and l \parallel m)$

3.2 $\forall P\ \forall l,m,n\liesin P\ (l \meets n \imp l \meets m \OR m \meets
n)$

\medbreak\f
These axioms are a constructive formulation of Playfair's version of the
parallels axioms. Axiom~3.1 asserts the existence of a line $m$ parallel to any
given line $l$ through a given point $a$ lying out of $l$. Axiom~3.2 asserts the
uniqueness of the line, expressed in positive form: contraposing the axiom gives
$\forall P\ \forall l,m,n\liesin P\ (l \apart n \and l \parallel m \and m
\parallel n \imp l \parallel n)$, by theorem~2.33(iii), and contraposing again
gives $\forall P\ \forall l,m,n \liesin P\ \forall a\ (a \in l,n \and l
\parallel m \and m \parallel n \imp l = n)$. (See theorem~3.2(i) and
theorem~3.3(i) for a stronger form of this argument.)

When we come to add congruence, in the next chapter, we shall find that
axiom~3.1 is provable (see theorem~5.2(ii)).

\subhead{3.2. Consequences of the axioms of parallels}
In this chapter (until we consider triple models in \S3.9), consider an
arbitrary Euclidean incidence-order geometry \allowbreak $\iogeom{}$. All the
theorems of chapters~1 and 2 still apply.

We shall assume that the geometry satisfies the closest-point hypothesis, in its
strongest form, lsCPH.

\theorem 3.1.

\item{(i)} $\forall P\ \forall a\!\out\!P\ \exists Q\ (a \in Q \and P \parallel
Q)$

\item{(ii)} $\forall P\ \forall l\ (P \parallel l \imp \exists Q\ (l \liesin Q
\and P \parallel Q))$

\item{(iii)} $\forall P,Q,R\ (P \meets R \imp P \meets Q \OR Q \meets R)$

\item{(iv)} $\forall P,Q\ \forall l,m \liesin Q\ (P \meets m \imp P \meets l
\OR l \meets m)$

\item{(v)} $\forall P,Q\ \forall l\ (P \meets l \imp P \meets Q \OR Q \meets l)$

\item{(vi)} $\forall P,Q\ \forall l,m\ (l,m \liesin Q \and l \meets m \and P
\meets Q \imp P \meets l;m)$

\indentedlayout{

\proof

(i)

Consider any plane $P$ and any point $a \out P$.

\ind Choose contralinear points $b,c,d \from P$.

\ind Then $\apart\!(b,c,d)$,

\ind and $bc,bd \liesin P$,

\ind so $a \out bc,bd$,

\ind so by axiom~3.1 choose a line $l$ such that $a \in l$ and $bc \parallel l$,

\ind and choose a line $m$ such that $a \in m$ and $bd \parallel m$.

\ind Since $bc \parallel l$, choose a plane $R$ such that $bc,l \liesin R$.

\ind Since $bd \parallel m$, choose a plane $S$ such that $bd,m \liesin S$.

\ind Since $a \in l \liesin R$ and $a \in m \liesin S$ but $a \out P$, we have
$R,S \apart P$.

\ind Since $bc \liesin R,P$ and $bd \liesin S,P$, this gives $R \meets_{bc} P$
and $S \meets_{bd} P$.

\ind Now, $d \out bc$ but $d \in P$, so $d \out R$;

\ind but $d \in bd \liesin S$,

\ind so $R \apart S$.

\ind Also, $b \in bc \liesin R$ and $b \in bd \liesin S$.

\ind Also, since $b \in P$ but $a \out P$, we have $a\apart b$.

\ind It follows then that $ab \liesin R,S$,

\ind so $R \meets_{ab} S$.

\ind Since $b \in bc$ and $bc \parallel l$, theorem~2.30 gives $b \out l$.

\ind By theorem~1.4(i) choose a point $e \from l$ such that $e \apart a$.

\ind Then, since $b \out l = ea$, we have $e \out ab$,

\ind but, since $e \in l \liesin R$ and $R \meets_{ab} S$, we have $e \out S$,

\ind so $e \out m$,

\ind so $l \apart m$,

\ind and since $a \in l,m$ this gives $l \meets m$,

\ind so by theorem~1.11(ii) choose $Q$ as the plane such that $l,m \liesin Q$.

\ind Note that $a \in l \liesin Q$ but $a \out P$, so $P \apart Q$.

\ind Suppose $P \meets Q$.

\iind Choose the line $n$ such that $P \meets_n Q$.

\iind Since $l,m,n \liesin Q$, axiom~3.2 gives $l \meets n \OR n \meets m$.

\iind Suppose $l \meets n$.

\iiind Choose the point $f$ such that $l \meets_f n$.

\iiind Then $f \in l \liesin R$ and $f \in n \liesin P$,

\iiind so, since $R \meets_{bc} P$, we have $f \in bc$,

\iiind which contradicts $bc \parallel l$.

\iind This rules out $l \meets n$.

\iind Suppose $n \meets m$.

\iiind Choose the point $g$ such that $n \meets_g m$.

\iiind Then $g \in n \liesin P$ and $g \in m \liesin S$,

\iiind so, since $S \meets_{bd} P$, we have $g \in bd$,

\iiind which contradicts $bd \parallel m$.

\iind This rules out $n \meets m$.

\iind This gives a contradiction.

\ind This shows that $\NOT\; P \meets Q$.

\ind Then by theorem~2.31(iii) $P \parallel Q$.

\ind Thus $\exists Q\ (a \in Q \and P \parallel Q)$.

This shows that $\forall P\ \forall a \out P\ \exists Q\ (a \in Q \and P
\parallel Q)$.

\medbreak

(ii)

Consider any plane $P$ and any line $l$ such that $P \parallel l$.

\ind Choose a point $a \in l$.

\ind By theorem~2.34 $a \out P$.

\ind By part~(i) choose a plane $Q$ such that $a \in Q$ and $P \parallel
Q$.

\ind By theorem~1.4(ii) choose a point $b \in P$ such that $b \out l$.

\ind By theorem~1.11(i) choose the plane $R$ such that $b \in R$ and $l \liesin
R$.

\ind Also, since $P \parallel Q$, theorem~2.30 gives $b \out Q$,

\ind so $Q \apart R$;

\ind then, since $a \in Q$ and $a \in l \liesin R$, we have $Q \meets R$,

\ind so choose the line $m$ such that $Q \meets_m R$,

\ind giving $a \in m$.

\ind Similarly, since $a \in R$ but $a \out P$, we have $P \apart R$,

\ind and, since $b \in P,R$, we have $P \meets R$,

\ind so choose the line $n$ such that $P \meets_n R$,

\ind giving $b \in n$.

\ind Suppose $l \apart m$.

\iind Since $a \in l,m$, we have $l \meets m$,

\iind so, since $l,m,n \liesin R$, axiom~3.2 gives $l \meets n \OR n \meets
m$,

\iind so by theorem~2.36(i,iii) $P \meets l \OR P \meets Q$,

\iind which contradicts $P \parallel l$ and $P \parallel Q$.

\ind This shows that $l=m$.

\ind Since $m \liesin Q$, we have $l \liesin Q$.

\ind Thus $\exists Q\ (l \liesin Q \and P \parallel Q)$.

This shows that $\forall P\ \forall l\ (P \parallel l \imp \exists Q\ (l \liesin
Q \and P \parallel Q))$.

\medbreak

(iii)

Consider any planes $P,Q,R$ such that $P \meets R$.

\ind Choose the line $l$ such that $P \meets_l R$.

\ind Choose a point $a \in l$, giving $a \in P,R$.

\ind By theorem~1.4(ii) choose a point $b \from Q$ such that $b \out l$,

\ind giving $b \apart a$.

\ind By theorem~1.4(i) choose a point $c \from l$ such that $c \apart a$.

\ind Since $b \out l=ac$, the points $a,b,c$ are contralinear.

\ind By theorem~2.7(iii) choose a plane $S \apart P,Q,R,abc$ such that
$ab \liesin S$.

\ind Since $a \in P,R,S$, we have $P,R \meets S$,

\ind so choose the lines $m_1,m_2$ such that $P \meets_{m_1} S$ and $R
\meets_{m_2} S$,

\ind giving $a \in m_1,m_2$.

\ind Since $b \in Q,S$, we have $Q \meets S$,

\ind so choose the line $m_3$ such that $Q \meets_{m_3} S$,

\ind giving $b \in m_3$.

\ind Since $S \apart abc$, axiom~1.6 gives $a;b;c \out S$,

\ind but in fact $a,b \in S$, so $c \out S$,

\ind and since $c \in l$ this implies $l \liesout S$.

\ind Then, since $a \in l,S$, this gives $l \meets_a S$.

\ind By theorem~1.4(i) choose a point $d\from m_1$ such that $d \apart a$.

\ind Then $d \in P,S$,

\ind so $d \out l$,

\ind so, since $P \meets_l R$, we have $d \out R$,

\ind so $d \out m_2$,

\ind so $m_1 \apart m_2$.

\ind Since $a \in m_1,m_2$ this gives $m_1 \meets m_2$,

\ind and since $m_1,m_2,m_3 \liesin S$, axiom~3.2 gives $m_1 \meets m_3 \OR
m_3 \meets m_2$,

\ind hence by theorem~2.36(iii) $P \meets Q \OR Q \meets R$.

This shows that $\forall P,Q,R\ (P \meets R \imp P \meets Q \OR Q \meets R)$.

\medbreak

(iv)

Consider any planes $P,Q$ and any lines $l,m \liesin Q$ such that $P \meets m$.

\ind Then $m \liesout P$, so choose a point $a \from m$ such that $a \out P$.

\ind Since $m \liesin Q$ this implies $a \in Q$,

\ind and so $P \apart Q$.

\ind Choose the point $b$ such that $P \meets_b m$.

\ind Since $m \liesin Q$ this implies $b \in Q$,

\ind so $P \meets Q$,

\ind so choose the line $n$ such that $P \meets_n Q$,

\ind giving $b \in n$ and $a \out n$,

\ind so $n \apart m$,

\ind so $n \meets_b m$.

\ind Since $l,m,n \liesin Q$, axiom~3.2 gives $n \meets l \OR l \meets m$,

\ind and hence by theorem~2.36(i) $P \meets l \OR l \meets m$.

This shows that $\forall P,Q\ \forall l,m \liesin Q\ (P \meets m \imp P \meets l
\OR l \meets m)$.

\medbreak

(v)

Consider any planes $P,Q$ and any line $l$ such that $P \meets l$.

\ind Choose the point $a$ such that $P \meets_a l$;

\ind and since $l \liesout P$ choose a point $b \from l$ such that $b \out P$.

\ind By theorem~2.7(iii) choose planes $R_1,R_2$ such that $R_1 \apart R_2$
and $l \liesin R_1,R_2$.

\ind Then $a \in l \liesin R_1,R_2$,

\ind so $R_1 \meets R_2$,

\ind so by part~(iii) $R_1 \meets Q \OR Q \meets R_2$.

\ind Choose a plane $R$ as $R_1$ or $R_2$ such that $Q \meets R$.

\ind Then $a,b \in l \liesin R$,

\ind so, since $b \out P$, we have $P \apart R$,

\ind and since $a \in P,R$ this gives $P \meets R$.

\ind Choose the lines $m,n$ such that $P \meets_m R$ and $Q \meets_n R$.

\ind Since $b \out P$, we have $b \out m$;

\ind but $b \in l$, so $l \apart m$.

\ind Now, $a \in m$,

\ind so since $a \in l$ we have $m \meets_a l$,

\ind so, since $l,m,n \liesin R$, axiom~3.2 gives $m \meets n \OR n \meets l$,

\ind hence by theorem~2.36(iii,i) $P \meets Q \OR Q \meets l$.

This shows that $\forall P,Q\ \forall l\ (P \meets l \imp P \meets Q \OR Q
\meets l)$.

\medbreak

(vi)

Consider any planes $P,Q$ and any lines $l,m$ such that $l,m \liesin Q$ and $l
\meets m$ and $P \meets Q$.

\ind Choose the line $n$ such that $P \meets_n Q$.

\ind Then $n \liesin Q$, so by axiom~3.2 $l \meets n \OR n \meets m$.

\ind Suppose $l \meets n$.

\iind Choose the point $a$ such that $l \meets_a n$.

\iind Then by theorem~2.36(i) $P \meets_a l$,

\iind so $P \meets l$.

\ind This shows that $l \meets n \imp P \meets l$.

\ind Similarly $n \meets m \imp P \meets m$.

\ind Thus $P \meets l;m$.

This shows that $\forall P,Q\ \forall l,m\ (l,m \liesin Q \and l \meets m \and P
\meets Q \imp P \meets l;m)$. \qed }

\theorem 3.2.

\item{(i)} $\forall l,m,n\ (l \parallel m \and m \parallel n \and l \apart n
\imp l \parallel n)$

\item{(ii)} $\forall P\ \forall l,m\ (l \parallel m \and P \parallel m \and l
\liesout P \imp P \parallel l)$

\item{(iii)} $\forall P,Q\ \forall l\ (P \parallel l \and P \parallel Q \and l
\liesout Q \imp l \parallel Q)$

\item{(iv)} $\forall P,Q,R\ (P \parallel Q \and Q \parallel R \and P \apart R
\imp P \parallel R)$

\item{(v)} $\forall P\ \forall l,m,n\liesin P\ (l \meets m \and m \parallel n
\imp l \meets n)$

\item{(vi)} $\forall P\ \forall l,m\ (P \meets l \and l \parallel m \imp P
\meets m)$

\item{(vii)} $\forall P,Q\ \forall l\ (P \parallel Q \and Q \meets l \imp P
\meets l)$

\indentedlayout{

\proof

(i)

Consider any lines $l,m,n$ such that $l \parallel m$ and $m \parallel n$ and $l
\apart n$.

\ind Since $l \parallel m$, choose a plane $P$ such that $l,m \liesin P$.

\ind Since $m \parallel n$, choose a plane $Q$ such that $m,n \liesin Q$.

\ind Since $l \apart n$, use theorem~1.1(i) to choose a point $a \from l$ such
that $a \out n$.

\ind By axiom~3.1 choose a line $l'$ such that $a \in l'$ and $n \parallel
l'$.

\ind Since $n \parallel l'$, choose a plane $R$ such that $n,l' \liesin R$.

\ind Suppose $l \apart l'$.

\iind Suppose $P \apart R$.

\iiind Since $a \in l \liesin P$ and $a \in l' \liesin R$, we have $P \meets
R$,

\iiind so choose the line $l''$ such that $P \meets_{l''} R$,

\iiind giving $a \in l''$.

\iiind Suppose $l \apart l''$.

\iiiind Since $a \in l,l''$ we have $l \meets l''$,

\iiiind and since $l,m,l'' \liesin P$, axiom~3.2 gives $l \meets m \OR m
\meets l''$.

\iiiind But in fact $l \parallel m$, so $m \meets l''$,

\iiiind so choose a point $b \in m,l''$.

\iiiind Then $b \in Q,R$.

\iiiind Suppose $Q \apart R$.

\iiiiind Then $Q \meets_n R$,

\iiiiind so $b \in n$.

\iiiiind We now have a contradiction between $b \in m,n$ and $m \parallel n$.

\iiiind This shows that $Q=R$,

\iiiind so, since $P \apart R$, we have $P \apart Q$,

\iiiind so $P \meets_m Q$.

\iiiind Since also $P \meets_{l''} R$ and $Q=R$, we have
$\forall c\ (c \in m \iff c \in P,Q \iff c \in P,R \iff c \in l'')$,

\iiiind so by theorem~1.1(ii) $m=l''$.

\iiiind This contradicts $m \meets l''$.

\iiind This shows that $l=l''$.

\iiind Since $l'' \liesin R$, this gives $l \liesin R$.

\iiind Since $l \apart l'$ and $a \in l,l'$, we have $l \meets l'$,

\iiind and since $l,n,l' \liesin R$, axiom~3.2 gives $l \meets n \OR n \meets
l'$.

\iiind But in fact $n \parallel l'$, so $l \meets n$,

\iiind so choose the point $c$ such that $l \meets_c n$.

\iiind Then $c \in P,Q$.

\iiind Suppose $P \apart Q$.

\iiiind Then $P \meets_m Q$,

\iiiind so $c \in m$.

\iiiind We now have a contradiction between $c \in m,n$ and $m \parallel n$.

\iiind This shows that $P=Q$,

\iiind so, since $P \apart R$, we have $Q \apart R$,

\iiind so $Q \meets_n R$.

\iiind Since also $P \meets_{l''} R$ and $l = l''$ and $P=Q$ we have \newline
$\forall c\ (c \in l \iff c \in l'' \iff c \in P,R \iff c \in Q,R \iff c \in
n)$,

\iiind so by theorem~1.1(ii) $l=n$.

\iiind This contradicts $l \apart n$.

\iind This shows that $P=R$.

\iind Thus $l,m,n,l' \liesin P$.

\iind Now $l \meets_a l'$, so, applying axiom~3.2 twice, $l \meets m \OR m
\meets n \OR n \meets l'$,

\iind which by theorem~2.33(ii) contradicts $l \parallel m$, $m \parallel n$,
and $n \parallel l'$.

\ind This shows that $l=l'$.

\ind Since $n \parallel l'$, theorem~2.31(vii,iv) give $l \parallel n$.

This shows that $\forall l,m,n\ (l \parallel m \and m \parallel n \and l \apart
n \imp l \parallel n)$.

\medbreak

(ii)

Consider any plane $P$ and any lines $l,m$ such that $l \parallel m$ and $P
\parallel m$ and $l \liesout P$.

\ind Since $l \parallel m$, choose a plane $Q$ such that $l,m \liesin Q$.

\ind Suppose $P \meets l$.

\iind By theorem~3.1(iv) $P \meets m \OR m \meets l$,

\iind which by theorem~2.33(ii) and theorem~2.35(i) contradicts $P \parallel m$
and $l \parallel m$.

\ind This shows that $\NOT\,P \meets l$,

\ind and hence by theorem~2.35(ii) $P \parallel l$.

This shows that $\forall P\ \forall l,m\ (l \parallel m \and P \parallel m \and
l \liesout P \imp P \parallel l)$.

\medbreak

(iii)

Consider any planes $P,Q$ and any line $l$ such that $P \parallel l$ and $P
\parallel Q$ and $l \liesout Q$.

\ind Suppose $Q \meets l$.

\iind By theorem~3.1(v) $Q \meets P \OR P \meets l$,

\iind which by theorem~2.35(i) and theorem~2.31(ii) contradicts $P \parallel Q$
and $P \parallel l$.

\ind This shows that $\NOT\,Q \meets l$,

\ind and hence by theorem~2.35(ii) $Q \parallel l$.

This shows that $\forall P,Q\ \forall l\ (P \parallel l \and P \parallel Q \and
l \liesout Q \imp Q \parallel l)$.

\medbreak

(iv)

Consider any planes $P,Q,R$ such that $P \parallel Q$ and $Q \parallel R$ and $P
\apart R$.

\ind Suppose $P \meets R$.

\iind By theorem~3.1(iii) $P \meets Q \OR Q \meets R$,

\iind which by theorem~2.31(ii) contradicts $P \parallel Q$ and $Q \parallel R$.

\ind This shows that $\NOT\,P \meets R$,

\ind and hence by theorem~2.31(iii) $P \parallel R$.

This shows that $\forall P,Q,R\ (P \parallel Q \and Q \parallel R \and P \apart
R \imp P \parallel R)$.

\medbreak

(v)

Consider any plane $P$ and any lines $l,m,n\liesin P$ such that $l \meets m$ and
$m \parallel n$.

\ind By axiom~3.2, $l \meets n \OR n \meets m$,

\ind but theorem~2.33(i,ii) rule out $n \meets m$,

\ind so in fact $l \meets n$.

This shows that $\forall P\ \forall l,m,n\liesin P\ (l \meets m \and m \parallel
n \imp l \meets n)$.

\medbreak

(vi)

Consider any plane $P$ and any lines $l,m$ such that $P \meets l$ and $l
\parallel m$.

\ind Choose a plane $Q$ such that $l,m \liesin Q$.

\ind By theorem~3.1(iv) $P \meets m \OR m \meets l$.

\ind But theorem~2.33(iv,ii) rule out $m \meets l$.

\ind So in fact $P \meets m$.

This shows that $\forall P\ \forall l,m\ (P \meets l \and l \parallel m \imp P
\meets m)$.

\medbreak

(vii)

Consider any planes $P,Q$ and any line $l$ such that $P \parallel Q$ and $Q
\meets l$.

\ind By theorem~3.1(v) $Q \meets P \OR P \meets l$.

\ind But theorem~2.31(iv,ii) rule out $Q \meets P$.

\ind So in fact $P \meets l$.

This shows that $\forall P,Q\ \forall l\ (P \parallel Q \and Q \meets l \imp P
\meets l)$. \qed }

\theorem 3.3.

\item{(i)} $\forall l\ \forall a \out l\ \exists!m\ (a \in m
\and l \parallel m)$

\item{(ii)} $\forall P\ \forall l\parallel P\ \exists!Q\ (l \liesin Q \and P
\parallel Q)$

\item{(iii)} $\forall P\ \forall a\out P\ \exists! Q\ (a \in Q \and P \parallel
Q)$

\item{(iv)} $\forall P,Q\ \forall m\ (P \parallel Q,m \and \exists a\ a \in
Q,m \imp m \liesin Q)$

\item{(v)} $\forall P\ \forall l,m\ (P,l \parallel m \and \exists a\ a \in
P,l \imp l \liesin P)$

\indentedlayout{

\proof

(i)

Consider any line $l$ and point $a \out l$.

\ind By axiom~3.1 choose a line $m$ such that $a \in m$ and $l \parallel m$.

\ind Consider any line $n$.

\iind Suppose $m=n$.

\iiind Then $a \in n$ and, by theorem~2.33(vii), $l \parallel n$.

\iind This shows that $m=n \imp a \in n \and l \parallel n$.

\iind Conversely, suppose $a \in n$ and $l \parallel n$.

\iiind Since $l \parallel m$ choose a plane $P$ such that $l,m \liesin P$.

\iiind Since $l \parallel n$ choose a plane $Q$ such that $l,n \liesin Q$.

\iiind Then, since $a \in m \liesin P$ and $a \in n \liesin Q$ and $l \liesin
P,Q$, theorem~1.11(i) gives $P=Q$,

\iiind so $l,m,n \liesin P$.

\iiind Suppose $m \apart n$.

\iiiind Then, since $a \in m,n$, we have $m \meets n$,

\iiiind so by axiom~3.2 $m \meets l \OR l \meets n$,

\iiiind but this contradicts $l \parallel m$ and $l \parallel n$.

\iiind This shows that $m=n$.

\iind This shows that $a \in n \and l \parallel n \imp m=n$.

\ind This shows that $\forall n\ (m=n \iff a \in n \and l \parallel n)$.

\ind Thus $\exists m\ \forall n\ (m=n \iff a \in n \and l \parallel n)$,

\ind i.e., $\exists!m\ (a \in m \and l \parallel m)$.

This shows that $\forall l\ \forall a \out l\ \exists!m\ (a \in m \and l
\parallel m)$.

\medbreak

(ii)

Consider any plane $P$ and any line $l$ parallel to $P$.

\ind By theorem~3.1(ii) choose a plane $Q$ such that $l \liesin Q$ and $P
\parallel Q$.

\ind Consider any plane $R$.

\iind Suppose $Q=R$.

\iiind Then $l \liesin R$ and by theorem~2.31(vii) $P \parallel R$.

\iind This shows that $Q=R \imp l \liesin R \and P \parallel R$.

\iind Conversely suppose $l \liesin R$ and $P \parallel R$.

\iiind Suppose $Q \apart R$.

\iiiind Choose a point $a \in l$.

\iiiind Then $a \in Q,R$,

\iiiind so $Q \meets R$,

\iiiind so by theorem~3.1(iii) $Q \meets P \OR P \meets R$,

\iiiind which by theorem~2.31(i,ii) contradicts $P \parallel Q$ and $P \parallel
R$

\iiind This shows that $Q=R$.

\iind This shows that $l \liesin R \and P \parallel R \imp Q=R$.

\ind This shows that $\forall R\ (Q=R \iff l \liesin R \and P \parallel R)$,

\ind and hence $\exists Q\ \forall R\ (Q=R \iff l \liesin R \and P \parallel
R)$,

\ind i.e., $\exists!Q\ (l \liesin Q \and P \parallel Q)$.

This shows that $\forall P\ \forall l\parallel P\ \exists!Q\ (l \liesin Q \and P
\parallel Q)$.

\medbreak

(iii)

Consider any plane $P$ and any point $a \out P$.

\ind By theorem~3.1(i) choose a plane $Q$ such that $a \in Q$ and $P \parallel
Q$.

\ind Consider any plane $R$.

\iind Suppose $Q=R$.

\iiind Then by theorem~2.31(vii) $a \in R \and P \parallel R$.

\iind This shows that $Q = R \imp a \in R \and P \parallel R$.

\iind Conversely suppose $a \in R$ and $P \parallel R$.

\iiind Suppose $Q \apart R$.

\iiiind Then, since $a \in Q,R$, we have $Q \meets R$,

\iiiind so by theorem~3.1(iii) $Q \meets P \OR P \meets R$,

\iiiind but by theorem~2.31(ii) this contradicts $P \parallel Q$ and $P
\parallel R$.

\iiind This shows that $Q = R$.

\iind This shows that $a \in R \and P \parallel R \imp Q = R$.

\iind Thus $Q = R \iff a \in R \and P \parallel R$.

\ind This shows that $\forall R\ (Q = R \iff a \in R \and P \parallel R)$,

\ind so $\exists! Q\ (a \in Q \and P \parallel Q)$.

This shows that $\forall P\ \forall a\out P\ \exists! Q\ (a \in Q \and P
\parallel Q)$.

\medbreak

(iv)

Consider any planes $P,Q$ and any line $m$ such that $P \parallel Q,m$ and
$\exists a\ a \in Q,m$.

\ind Suppose $m \liesout Q$.

\iind Then since $\exists a\ a \in Q,m$ this means $Q \meets m$,

\iind so by theorem~3.1(v) $Q \meets P \OR P \meets m$,

\iind which are both false by theorem~2.31(ii) and theorem~2.35(i).

\ind This shows that $\NOT\, m \liesout Q$,

\ind so by theorem~1.13 $m \liesin Q$.

This shows that $\forall P,Q\ \forall m\ (P \parallel Q,m \and \exists a\ a \in
Q,m \imp m \liesin Q)$.

\medbreak

(v)

Consider any plane $P$ and any lines $l,m$ such that $P,l \parallel m$ and
$\exists a\ a \in P,l$.

\ind Then by theorem~3.2(ii) $l \liesout P \imp P \parallel l$.

\ind But since $\exists a\ a \in P,l$ we cannot have $P \parallel l$.

\ind So by theorem~1.13 $l \liesin P$.

This shows that $\forall P\ \forall l,m\ (P,l \parallel m \and \exists a\ a \in
P,l \imp l \liesin P)$. \qed }

\defn Lines $l$ and $m$ are \i{preparallel}, $l \preparallel m$, iff $\exists
n\ l,m \parallel n$.

\theorem 3.4.

\item{(i)} $\forall l\ l \preparallel l$

\item{(ii)} $\forall l,m\ (l \preparallel m \imp m \preparallel l)$

\item{(iii)} $\forall l,m,n\ (l \preparallel m \and m \preparallel n \imp l
\preparallel n)$

\item{(iv)} $\forall l,m\ (l \parallel m \iff l \apart m \and l \preparallel
m)$

\item{(v)} $\forall P\ \forall l\liesin P\ \forall m\ (l \preparallel m \iff
\exists n\liesin P\ l,m \parallel n)$

\item{(vi)} $\forall l,m\ \NOT(l \preparallel m \and l \meets m)$

\item{(vii)} $\forall P\ \forall l,m \liesin P\ (l \preparallel m \iff
\NOT\, l \meets m)$

\item{(viii)} $\forall P\ \forall l,m\ (P \meets l \and l \preparallel m \imp P
\meets m)$

\item{(ix)} $\forall P\ \forall l,m,n \liesin P\ (l \meets m \and m
\preparallel n \imp l \meets n)$

\item{(x)} $\forall l,l',m,m'\ (l \preparallel l' \and l' \meets
m' \and m' \preparallel m \imp l \apart m)$

\item{(xi)} $\forall P\ \forall l,m\ (l \preparallel m \and m \liesin P \and
\exists a\ a \in P,l \imp l \liesin P)$

\indentedlayout{

\proof

(i)

Consider any line $l$.

\ind By theorem~1.4(iii) choose a point $a \out l$.

\ind By axiom~3.1 choose a line $m$ such that $a \in m$ and $l \parallel m$.

\ind Then $l,l \parallel m$, so $l \preparallel m$.

This shows that $\forall l\ l \preparallel l$.

\medbreak

(ii) is immediate from the definition.

\medbreak

(iii)

Consider any lines $l,m,n$ such that $l \preparallel m$ and $m \preparallel n$.

\ind Choose a line $l'$ such that $l,m \parallel l'$, and a line $n'$ such that
$m,n \parallel n'$.

\ind By theorem~2.10(ii) choose a point $a \out l,m,n,l',n'$.

\ind By axiom~3.1 choose a line $m'$ such that $a \in m'$ and $m \parallel m'$.

\ind Then $l,n,l',n' \apart m'$.

\ind Since $l' \parallel m$ and $m \parallel m'$ and $l' \apart m'$
theorem~3.2(i) gives $l' \parallel m'$,

\ind and so since $l \parallel l'$ and $l \apart m'$ theorem~3.2(i) gives
$l \parallel m'$.

\ind Similarly since $n' \parallel m$ and $m \parallel m'$ and $n' \apart m'$
theorem~3.2(i) gives $n' \parallel m'$,

\ind and so since $n \parallel n'$ and $n \apart m'$ theorem~3.2(i) gives
$n \parallel m'$.

\ind Thus $l \preparallel n$.

This shows that $\forall l,m,n\ (l \preparallel m \and m \preparallel n \imp l
\preparallel n)$.

\medbreak

(iv)

Consider any lines $l,m$.

\ind Suppose $l \parallel m$.

\iind It is immediate that $l \apart m$.

\iind By theorem~2.10(ii) choose a point $a \out l,m$.

\iind By axiom~3.1 choose a line $n$ such that $a \in n$ and $l \parallel n$.

\iind Then $m \apart n$,

\iind so by theorem~3.2(i) $m \parallel n$.

\iind Since $l,m \parallel n$ this gives $l \preparallel m$.

\ind This shows that $l \parallel m \imp l \apart m \and l \preparallel m$.

\ind Conversely suppose $l \apart m$ and $l \preparallel m$.

\iind Choose a line $n$ such that $l,m \parallel n$.

\iind By theorem~3.2(i) $l \parallel m$.

\ind This shows that $l \apart m \and l \preparallel m \imp l \parallel m$.

This shows that $\forall l,m\ (l \parallel m \iff l \apart m \and l \preparallel
m)$.

\medbreak

(v)

Consider any plane $P$, any line $l \liesin P$, and any line $m$.

\ind Suppose $l \preparallel m$.

\iind Choose a line $n'$ such that $l,m \parallel n'$.

\iind By theorem~2.8(v) choose a point $a \in P$ such that $a \out l,m,n'$.

\iind By axiom~3.1 choose a line $n$ such that $a \in n$ and $n' \parallel
n$.

\iind Then $l,m \apart n$,

\iind so since $l \parallel n'$ and $n' \parallel n$ theorem~3.2(i) gives $l
\parallel n$,

\iind and since $m \parallel n'$ and $n' \parallel n$ theorem~3.2(i) gives $m
\parallel n$.

\iind By theorem~2.36(viii) $n \liesin P$.

\iind Hence $\exists n\liesin P\ l,m \parallel n$.

\ind This shows that $l \preparallel m \imp \exists n\liesin P\ l,m \parallel
n$.

\ind The converse is immediate.

This shows that $\forall P\ \forall l\liesin P\ \forall m\ (l \preparallel m
\iff \exists n\liesin P\ l,m \parallel n)$.

\medbreak

(vi)

Consider any lines $l,m$ such that $l \preparallel m$ and $l \meets m$.

\ind Since $l \meets m$ we have $l \apart m$,

\ind so by part~(iv) $l \parallel m$.

\ind But this is a contradiction by theorem~2.33(ii).

This shows that $\forall l,m\ \NOT(l \preparallel m \and l \meets m)$.

\medbreak

(vii)

Consider any plane $P$ and any lines $l,m \liesin P$.

\ind Part~(vi) gives $l \preparallel m \imp \NOT\, l \meets m$.

\ind Conversely suppose $\NOT\, l \meets m$.

\iind By theorem~2.8(v) choose a point $a \from P$ such that $a \out l,m$.

\iind By axiom~3.1 choose a line $l'$ such that $a \in l'$ and $l \parallel
l'$.

\iind Then $m \apart l'$,

\iind and by theorem~2.36(viii) $l' \liesin P$.

\iind Suppose $m \meets l'$.

\iiind Then by axiom~3.2 $m \meets l \OR l \meets l'$.

\iiind But $m \meets l$ is ruled out, and by theorem~2.33(ii) so is $l \meets
l'$.

\iiind This is a contradiction.

\iind This shows that $\NOT\, m \meets l'$.

\iind Hence by theorem~2.33(iii) $m \parallel l'$.

\iind Hence $l \preparallel m$.

\ind This shows that $\NOT\, l \meets m \imp l \preparallel m$.

This shows that $\forall P\ \forall l,m \liesin P\ (l \preparallel m \iff \NOT\,
l \meets m)$.

\medbreak

(viii)

Consider any plane $P$ and any lines $l,m$ such that $P \meets l$ and $l
\preparallel m$.

\ind By theorem~2.35(iii) $P \meets m \OR m \apart l$.

\ind Suppose $m \apart l$.

\iind Then by part~(iv) $l \parallel m$,

\iind so choose a plane $Q$ such that $l,m \liesin Q$.

\iind By theorem~3.1(iv) $P \meets m \OR m \meets l$,

\iind but theorem~2.33(ii) rules out $m \meets l$,

\iind so in fact $P \meets m$.

\ind This shows that $m \apart l \imp P \meets m$.

\ind Thus in either case $P \meets m$.

This shows that $\forall P\ \forall l,m\ (P \meets l \and l \preparallel m \imp
P \meets m)$.

\medbreak

(ix)

Consider any plane $P$ and any lines $l,m,n \liesin P$ such that $l \meets m$
and $m \preparallel n$.

\ind Then by axiom~3.2 $l \meets n \OR n \meets m$.

\ind But parts~(ii,vi) rule out $n \meets m$,

\ind so in fact $l \meets n$.

This shows that $\forall P\ \forall l,m,n \liesin P\ (l \meets m \and m
\preparallel n \imp l \meets n)$.

\medbreak

(x)

Consider any lines $l,l',m',m$ such that $l \preparallel l'$ and $l' \meets m'$
and $m' \preparallel m$.

\ind Then $l' \apart m'$,

\ind so $l' \apart l \OR l \apart m \OR m \apart m'$.

\ind Suppose $l' \apart l$.

\iind Then by part~(iv) $l \parallel l'$.

\iind Choose the point $a$ such that $l' \meets_a m'$.

\iind Choose a point $b \from l'$ such that $a \apart b$,

\iind and a point $c \from m'$ such that $a \apart c$.

\iind Choose a point $d \in l$.

\iind Since $l' \meets_a m'$ we have $c \out l' = ab$.

\iind Since $l \parallel l'$ we have $d \out l' = ab$.

\iind By theorem~2.10(i) choose a point $e \out abc,abd$.

\iind Then $e \out ab$, so define the plane $P' \equiv abe$.

\iind Now $a,b,c,e$ are contraplanar, and so are $a,b,d,e$,

\iind so $c,d \out P'$,

\iind so by theorem~3.1(i) choose a plane $P$ such that $d \in P$ and $P
\parallel P'$.

\iind Then since $l' = ab \liesin P'$ theorem~2.36(v) gives $P \parallel l'$,

\iind so since $P,l \parallel l'$ and $d \in P,l$ theorem~3.3(v) gives $l
\liesin P$.

\iind Since $c \in m'$ but $c \out P'$ we have $m' \liesout P'$,

\iind so since $a \in l' \liesin P'$ and $a \in m'$ this gives $P' \meets_a
m'$.

\iind Since $P \parallel P' \meets m' \preparallel m$ theorem~3.2(vii) and
part~(viii) give $P \meets m$,

\iind so $m \liesout P$,

\iind so since $l \liesin P$ theorem~1.13(b$''$) gives $l \apart m$.

\ind This shows that $l' \apart l \imp l \apart m$.

\ind Similarly $m \apart m' \imp l \apart m$.

\ind Thus in all three cases $l \apart m$.

This shows that $\forall l,l',m,m'\ (l \preparallel l' \and l' \meets m' \and m'
\preparallel m \imp l \apart m)$.

\medbreak

(xi)

Consider any plane $P$ and any lines $l,m$, such that $l \preparallel m$ and $m
\liesin P$ and $\exists a\ a \in P,l$.

\ind By part~(v) choose a line $n \liesin P$ such that $l,m \parallel n$.

\ind Then since $\exists a\ a \in P,l$ theorem~2.36(viii) gives $l \liesin P$.

This shows that $\forall P\ \forall l,m\ (l \preparallel m \and m \liesin P \and
\exists a\ a \in P,l \imp l \liesin P)$. \qed }

\defn Planes $P$ and $Q$ are \i{preparallel}, $P \preparallel Q$, iff
$\exists R\ P,Q \parallel R$.

\theorem 3.5.

\item{(i)} $\forall P\ P \preparallel P$

\item{(ii)} $\forall P,Q\ (P \preparallel Q \imp Q \preparallel P)$

\item{(iii)} $\forall P,Q,R\ (P \preparallel Q \and Q \preparallel R \imp P
\preparallel R)$

\item{(iv)} $\forall P,Q\ (P \parallel Q \iff P \apart Q \and P \preparallel
Q)$

\item{(v)} $\forall P,Q\ (P \preparallel Q \iff \NOT\, P \meets Q)$

\item{(vi)} $\forall P,Q\ \forall l\ (P \preparallel Q \and Q \meets l \imp P
\meets l)$

\item{(vii)} $\forall P,Q,R\ (P \meets Q \and Q \preparallel R \imp P \meets R)$

\indentedlayout{

\proof

These are all proved just like the corresponding statements in theorem~3.4,
using the properties of planes instead of the corresponding properties of lines.
To be explicit, we make the following replacements:

theorem~1.4(iii) $\to$ theorem~1.4(iv)

theorem~2.8(v), theorem~2.10(ii) $\to$ theorem~2.10(i)

theorem~2.33(ii) $\to$ theorem~2.31(ii)

theorem~2.33(iii) $\to$ theorem~2.31(iii)

theorem~2.35(iii) $\to$ theorem~2.35(iv)

axiom~3.1 $\to$ theorem~3.1(i)

axiom~3.2 $\to$ theorem~3.1(iii)

theorem~3.1(iv) $\to$ theorem~3.1(v)

theorem~3.2(i) $\to$ theorem~3.2(iv). \qed }

\defn A plane $P$ is \i{preparallel} to a line $l$, $P \preparallel l$ or $l
\preparallel P$, iff
$\exists Q\ Q \parallel P,l$ iff $\exists m\ P,l \parallel m$.

\theorem 3.6.

\item{(i)} The two conditions for $P \preparallel l$ are equivalent.

\item{(ii)} $\forall P\ \forall l\ (P \parallel l \iff l \liesout P \and P
\preparallel l)$

\item{(iii)} $\forall P\ \forall l\ (P \preparallel l \iff \NOT\; P \meets l)$

\item{(iv)} $\forall P,Q\ \forall l\ (P \meets l \and l \preparallel Q \imp P
\meets Q)$

\item{(v)} $\forall P,Q\ \forall l\ (P \preparallel Q \and Q \preparallel l
\imp P \preparallel l)$

\item{(vi)} $\forall P\ \forall l,m\ (P \preparallel l \and l \preparallel m
\imp P \preparallel m)$

\item{(vii)} $\forall P,Q\ \forall m\ (m \liesin Q \and P \preparallel Q \imp P
\preparallel m)$

\item{(viii)} $\forall P\ \forall l,m\ (l \liesin P \and l \preparallel m \imp P
\preparallel m)$

\item{(ix)} $\forall P\ \forall l\ (P \preparallel l \and \exists a\ a \in P,l
\imp l \liesin P)$

\indentedlayout{

\proof

(i)

Consider any plane $P$ and any line $l$.

\ind Suppose $\exists Q\ Q \parallel P,l$.

\iind Choose such a plane $Q$.

\iind By axiom~1.7 choose a point $a \from Q$.

\iind Then $a \out l$,

\iind so by axiom~3.1 choose a line $m$ such that $a \in m$ and $l \parallel
m$.

\iind By theorem~3.3(v) $m \liesin Q$,

\iind so by theorem~2.36(v) $P \parallel m$.

\iind Thus $\exists m\ P,l \parallel m$.

\ind This shows that $\exists Q\ Q \parallel P,l \imp \exists m\ P,l \parallel
m$.

\ind Conversely suppose $\exists m\ P,l \parallel m$.

\iind Choose such a line $m$.

\iind By theorem~3.1(ii) choose a plane $Q$ such that $m \liesin Q$ and $P
\parallel Q$.

\iind By theorem~2.10(i) choose a point $a \out P,Q$.

\iind By theorem~3.1(i) choose a plane $R$ such that $a \in R$ and $P
\parallel R$.

\iind Since $a \out Q$ and $a \in R$ we have $Q \apart R$,

\iind so by theorem~3.2(iv) $Q \parallel R$,

\iind so by theorem~2.36(v) $m \parallel R$.

\iind By theorem~2.31(viii) $l \liesout Q;R$.

\iind Suppose $l \liesout Q$.

\iiind Then since $m \liesin Q$ and $m \parallel l$ theorem~2.36(ix) gives $Q
\parallel l$.

\iiind Thus $\exists Q\ Q \parallel P,l$.

\iind This shows that $l \liesout Q \imp \exists Q\ Q \parallel P,l$.

\iind Suppose $l \liesout R$.

\iiind Then since $R,l \parallel m$ theorem~3.2(ii) gives $R \parallel l$.

\iiind Thus, taking the bound variable $Q$ as $R$, we have $\exists Q\ Q
\parallel P,l$.

\iind This shows that $l \liesout R \imp \exists Q\ Q \parallel P,l$.

\iind Thus in both cases $\exists Q\ Q \parallel P,l$.

\ind This shows that $\exists m\ P,l \parallel m \imp \exists Q\ Q \parallel
P,l$.

This shows that the two conditions for $P \preparallel l$ are equivalent.

\medbreak

(ii)

Consider any plane $P$ and any line $l$.

\ind Suppose $P \parallel l$.

\iind By axiom~1.4 choose a point $a \from l$.

\iind Then $a \out P$,

\iind so $l \liesout P$.

\iind By theorem~2.10(ii) choose a point $b \out P,l$.

\iind By axiom~3.1 choose a line $m$ such that $b \in m$ and $l \parallel m$.

\iind Then $m \liesout P$,

\iind so by theorem~3.2(ii) $P \parallel m$,

\iind which together with $l \parallel m$ gives $P \preparallel l$.

\ind This shows that $P \parallel l \imp l \liesout P \and P \preparallel l$.

\ind Conversely suppose $l \liesout P$ and $P \preparallel l$.

\iind Choose a plane $Q$ such that $Q \parallel P,l$.

\iind By theorem~3.1(v) $P \meets l \imp P \meets Q \OR Q \meets l$,

\iind but both $P \meets Q$ and $Q \meets l$ are ruled out by
theorem~2.31(ii) and theorem~2.35(i),

\iind so $\NOT\; P \meets l$,

\iind so by theorem~2.35(ii) $P \parallel l$.

\ind This shows that $ l \liesout P \and P \preparallel l \imp P \parallel l$.

This shows that $\forall P\ \forall l\ (P \parallel l \iff l \liesout P \and P
\preparallel l)$.

\medbreak

(iii)

Consider any plane $P$ and any line $l$.

\ind Suppose $P \preparallel l$ and $P \meets l$.

\iind Choose a plane $Q$ such that $Q \parallel P,l$.

\iind Choose the point $a$ such that $P \meets_a l$.

\iind By theorem~3.3(iv) $l \liesin P$;

\iind but on the other hand $P \meets l$ implies $l \liesout P$.

\iind This is a contradiction.

\ind This shows that $P \preparallel l \imp \NOT\; P \meets l$.

\ind Suppose $\NOT\; P \meets l$.

\iind By theorem~2.10(ii) choose a point $a_1 \out P,l$.

\iind By theorem~3.1(i) choose a plane $Q_1$ such that $a_1 \in Q_1$ and $P
\parallel Q_1$.

\iind By theorem~2.10(ii) choose a point $a_2 \out P,l,Q_1$.

\iind By theorem~3.1(i) choose a plane $Q_2$ such that $a_2 \in Q_2$ and $P
\parallel Q_2$.

\iind Then $Q_1 \apart Q_2$, so by theorem~3.2(iv) $Q_1 \parallel Q_2$,

\iind so by theorem~2.31(viii) $l \liesout Q_1;Q_2$.

\iind Choose $i$ such that $l \liesout Q_i$.

\iind By theorem~3.1(v) $Q_i \meets l \imp Q_i \meets P \OR P \meets l$,

\iind but $Q_i \meets P$ is ruled out by theorem~2.31(ii), and $P \meets l$ is
ruled out by hypothesis,

\iind so in fact $\NOT\; Q_i \meets l$,

\iind so by theorem~2.35(ii) $Q_i \parallel l$,

\iind giving $P \preparallel l$.

\ind This shows that $\NOT\; P \meets l \imp P \preparallel l$.

This shows that $\forall P\ \forall l\ (P \preparallel l \iff \NOT\; P \meets
l)$.

\medbreak

(iv)

Consider any planes $P,Q$ and any line $l$ such that $P \meets l$ and $l
\preparallel Q$.

\ind Since $P \meets l$ theorem~3.1(v) gives $P \meets Q \OR Q \meets l$,

\ind but $Q \meets l$ is ruled out by part~(iii),

\ind so in fact $P \meets Q$.

This shows that $\forall P,Q\ \forall l\ (P \meets l \and l \preparallel Q \imp
P \meets Q)$.

\medbreak

(v) follows by contraposing theorem~3.5(vi), using part~(iii).

\medbreak

(vi) follows by contraposing theorem~3.4(viii), using part~(iii).

\medbreak

(vii)

Consider any planes $P,Q$ and any line $m$ such that $m \liesin Q$ and $P
\preparallel Q$.

\ind Suppose $P \meets m$.

\iind Then by theorem~2.36(ii) $P \meets Q$,

\iind which contradicts $P \preparallel Q$ by theorem~3.5(v).

\ind This shows that $\NOT\, P \meets m$,

\ind so by part~(iii) $P \preparallel m$.

This shows that $\forall P,Q\ \forall m\ (m \liesin Q \and P \preparallel Q \imp
P \preparallel m)$.

\medbreak

(viii)

Consider any plane $P$ and any lines $l,m$ such that $l \liesin P$ and $l
\preparallel m$.

\ind By theorem~2.10(ii) choose a point $a \out P,m$.

\ind Then $a \out l$,

\ind so by theorem~3.3(i) choose the line $n$ such that $a \in n$ and $l
\parallel n$.

\ind Then $m \apart n$ and $n \liesout P$,

\ind so by theorem~2.36(ix) $P \parallel n$.

\ind By theorem~3.4(iv,iii) $m \preparallel l \preparallel n$,

\ind so by theorem~3.4(iv) again $m \parallel n$.

\ind Thus $P \preparallel m$.

This shows that $\forall P\ \forall l,m\ (l \liesin P \and l \preparallel m \imp
P \preparallel m)$.

\medbreak

(ix)

By definition, $\forall P\ \forall l\ (l \liesout P \and \exists a\ a \in P,l
\imp P \meets l)$,

so, by contraposing, using part~(iii), $\forall P\ \forall l\ (P \preparallel l
\and \exists a\ a \in P,l \imp l \liesin P)$. \qed }

\theorem 3.7. $\forall P,Q,R\ \forall l,m\ (P \meets_l R \and Q \meets_m R
\and P \preparallel Q \imp l \preparallel m)$

\indentedlayout{

\proof

Consider any planes $P,Q,R$ and any lines $l,m$ such that $P \meets_l R$ and $Q
\meets_m R$ and $P \preparallel Q$.

\ind Choose a plane $S$ such that $P,Q \parallel S$.

\ind Since $P \meets R$ theorem~3.1(iii) gives $P \meets S \OR S \meets R$,

\ind but theorem~2.31(iii) rules out $P \meets S$,

\ind so in fact $S \meets R$.

\ind Choose the line $n$ such that $S \meets_n R$.

\ind By theorem~2.36(vi) $l,m \parallel n$,

\ind so $l \preparallel m$.

This shows that $\forall P,Q,R\ \forall l,m\ (P \meets_l R \and Q \meets_m R
\and P \preparallel Q \imp l \preparallel m)$. \qed }

\theorem 3.8.

\item{(i)} $\forall l\ \forall a\ \exists!m\ (a \in m \and l \preparallel m)$

\item{(ii)} $\forall P\ \forall a\ \exists! Q\ (a \in Q \and P \preparallel Q)$

\item{(iii)} $\forall P\ \forall l\ (P \preparallel l \imp \exists!Q\ (l \liesin
Q \and P \preparallel Q))$

\item{(iv)} $\forall P,P'\ \forall l,m,l',m'\ (l,m \liesin P \and l',m' \liesin
P' \and l \meets m \and l' \meets m' \and l \preparallel l' \and m \preparallel
m' \imp P \preparallel P')$

\item{(v)} $\forall^\text{cl} a,b,c\ \forall a',b',c'\ (a' \apart b',c' \and ab
\preparallel a'b' \and ac \preparallel a'c' \imp a',b',c' \cl)$

\item{(vi)} $\forall^\text{cp} a,b,c,d\ \forall a',b',c',d'\ (a' \apart
b',c',d' \and ab \preparallel a'b' \and ac \preparallel a'c' \and ad
\preparallel a'd' \imp a',b',c',d' \cp)$

\indentedlayout{

\proof

(i)

Consider any line $l$ and any point $a$.

\ind By theorem~1.4(iii) choose a point $b \out l$.

\ind By axiom~3.1 choose a line $n$ such that $b \in n$ and $l \parallel n$.

\ind By theorem~2.32 $a \out l;n$.

\ind Suppose $a \out l$.

\iind By axiom~3.1 choose a line $m$ such that $a \in m$ and $l \parallel m$.

\iind By theorem~3.4(iv) $l \preparallel m$.

\iind Thus $\exists m\ (a \in m \and l \preparallel m)$.

\ind This shows that $a \out l \imp \exists m\ (a \in m \and l \preparallel m)$.

\ind Suppose $a \out n$.

\iind By axiom~3.1 choose a line $m$ such that $a \in m$ and $n \parallel m$.

\iind Then $l \preparallel m$.

\iind Thus $\exists m\ (a \in m \and l \preparallel m)$.

\ind This shows that $a \out n \imp \exists m\ (a \in m \and l \preparallel
m)$.

\ind Thus in both cases $\exists m\ (a \in m \and l \preparallel m)$.

\ind To prove uniqueness, consider any lines $m_1,m_2$ such that $a \in
m_1,m_2$ and $l \preparallel m_1,m_2$.

\iind By theorem~3.4(ii,iii) $m_1 \preparallel m_2$,

\iind so choose a line $n'$ such that $m_1,m_2 \parallel n'$.

\iind Then by theorem~3.3(i) $m_1=m_2$.

\ind This shows that $\exists^{\le1} m\ (a \in m \and l \preparallel m)$.

\ind Thus $\exists! m\ (a \in m \and l \preparallel m)$.

This shows that $\forall l\ \forall a\ \exists! m\ (a \in m \and l \preparallel
m)$.

\medbreak

(ii) is proved just like part~(i), using theorem~1.4(iv) instead of
theorem~1.4(iii), theorem~2.34 instead of theorem~2.32, theorem~3.1(i) instead
of axiom~3.1, theorem~3.5(ii,iii,iv) instead of theorem~3.4(ii,iii,iv), and
theorem~3.3(iii) instead of theorem~3.3(i).

\medbreak

(iii)

Consider any plane $P$ and any line $l$ such that $P \preparallel l$.

\ind Choose a point $a\in l$.

\ind By part~(ii) choose the plane $Q$ such that $a \in Q$ and $P \preparallel
Q$.

\ind By theorem~3.6(v) $Q \preparallel l$,

\ind so by theorem~3.6(ix) $l \liesin Q$.

\ind Thus $\exists Q\ (l \liesin Q \and P \preparallel Q)$.

\ind For uniqueness, consider any planes $Q_1,Q_2$ such that $l \liesin
Q_1,Q_2$ and $P \preparallel Q_1,Q_2$.

\iind Then $a \in Q_1,Q_2$,

\iind so by part~(ii) $Q_1 = Q_2$.

\ind This shows that $\exists^{\le1} Q\ (l \liesin Q \and P \preparallel Q)$.

\ind Thus $\exists! Q\ (l \liesin Q \and P \preparallel Q)$.

This shows that $\forall P\ \forall l\ (P \preparallel l \imp \exists!Q\ (l
\liesin Q \and P \preparallel Q))$.

\medbreak

(iv)

Consider any planes $P,P'$ and any lines $l,m,l',m'$ such that $l,m \liesin P$
and $l',m' \liesin P'$ and $l \meets m$ and $l' \meets m'$ and $l \preparallel
l'$ and $m \preparallel m'$.

\ind Choose the point $a$ such that $l \meets_a m$.

\ind By part~(ii) choose the plane $Q$ such that $a \in Q$ and $Q
\preparallel P'$.

\ind By theorem~3.6(vii) $Q \preparallel l',m'$.

\ind so by theorem~3.6(vi) $Q \preparallel l,m$,

\ind so since $a \in Q,l,m$ theorem~3.6(ix) gives $l,m \liesin Q$.

\ind Hence by theorem~1.19(iv) $P = Q$,

\ind so $P \preparallel P'$.

This shows that $\forall P,P'\ \forall l,m,l',m'\ (l,m \liesin P \and l',m'
\liesin P' \and l \meets m \and l' \meets m' \and l \preparallel l' \and m
\preparallel m' \imp P \preparallel P')$.

\medbreak

(v)

Consider any contralinear points $a,b,c$ and any points $a',b',c'$, such that
$a' \apart b',c'$ and $ab \preparallel a'b'$ and $ac \preparallel a'c'$.

\ind Since $a'b' \preparallel ab \meets_a ac \preparallel a'c'$ theorem~3.4(x)
gives $a'b' \apart a'c'$,

\ind so $a'b' \meets_{a'} a'c'$,

\ind so $c' \out a'b'$, i.e., $a',b',c'$ are contralinear.

This shows that $\forall^\text{cl} a,b,c\ \forall a',b',c'\ (a' \apart b',c'
\and ab \preparallel a'b' \and ac \preparallel a'c' \imp a',b',c' \cl)$.

\medbreak

(vi)

Consider any contraplanar points $a,b,c,d$ and any points $a',b',c',d'$ such
that $a' \apart b',c',d'$ and $ab \preparallel a'b'$ and $ac \preparallel a'c'$
and $ad \preparallel a'd'$.

\ind Then $a,b,c$ are contralinear,

\ind so by part~(v) $a',b',c'$ are contralinear,

\ind so $ab \meets_a ac$ and $a'b' \meets_{a'} a'c'$,

\ind so by part~(iv) $abc \preparallel a'b'c'$.

\ind Since $d \out abc$ we have $abc \meets_a ad$.

\ind Then, since $a'b'c' \preparallel abc \meets ad \preparallel a'd'$,
theorem~3.5(vi) and theorem~3.4(viii) give $a'b'c' \meets a'd'$,

\ind so $a'd' \liesout a'b'c'$,

\ind so $d' \out a'b'c'$, i.e., $a',b',c',d'$ are contraplanar.

This shows that $\forall^\text{cp} a,b,c,d\ \forall a',b',c',d'\ (a' \apart
b',c',d' \and ab \preparallel a'b' \and ac \preparallel a'c' \and ad
\preparallel a'd' \imp a',b',c',d' \cp)$. \qed }

\theorem 3.9.

\item{(i)} $\forall Q,R_1,R_2\ \forall l,m\ \forall a_1,a_2\from l\
\forall b_1,b_2\from m\ (a_1,b_1 \in R_1 \and {a_2,b_2 \in R_2} \and {Q
\preparallel R_1,R_2} \imp ((a_1 \apart a_2 \and Q \meets l) \imp (b_1 \apart
b_2 \and Q \meets m)))$

\item{(ii)} $\forall R_1,R_2,R_3\ \forall l,m\ \forall a_1,a_2,a_3 \from l\
\forall b_1,b_2,b_3 \from m\ (a_1,b_1 \in R_1 \and a_2,b_2 \in R_2 \and
a_3,b_3 \in R_3 \and {R_1 \preparallel R_2,R_3} \and l \liesout R_2 \imp
(\B(a_1,a_2,a_3) \imp \B(b_1,b_2,b_3)))$

\item{(iii)} $\forall R_1,R_2,R_3\ \forall l,m\ \forall a_1,a_2,a_3 \from l\
\forall b_1,b_2,b_3 \from m\ (a_1,b_1 \in R_1 \and a_2,b_2 \in R_2 \and
a_3,b_3 \in R_3 \and {R_1 \preparallel R_2,R_3} \and l \liesout R_2 \imp (a_1
\sim_{a_2} a_3 \imp b_1 \sim_{b_2} b_3))$

\item{(iv)} $\forall R_1,R_2\ \forall l,m\ \forall o\from l,m\ \forall a_1,a_2
\from l\ \forall b_1,b_2 \from m\ (a_1,b_1 \in R_1 \and a_2,b_2 \in R_2 \and
{R_1 \preparallel R_2} \and {l \liesout R_2} \imp (\B(a_1,a_2,o) \imp
\B(b_1,b_2,o)))$

\item{(v)} $\forall R_1,R_2\ \forall l,m\ \forall o\from l,m\ \forall a_1,a_2
\from l\ \forall b_1,b_2 \from m\ (a_1,b_1 \in R_1 \and a_2,b_2 \in R_2 \and
{R_1 \preparallel R_2} \and {l \liesout R_2} \imp (a_1 \sim_o a_2 \imp b_1
\sim_o b_2))$

\item{(vi)} $\forall R_1,R_2\ \forall l,m\ \forall o\from l,m\ \forall
a_1,a_2\from l\ \forall b_1,b_2\from m\ (a_1,b_1 \in R_1 \and a_2,b_2\from R_2
\and {R_1 \preparallel R_2} \and l \liesout R_2 \imp (\B(a_1,o,a_2) \imp
\B(b_1,o,b_2)))$

\indentedlayout{

\proof

(i)

Consider any planes $Q,R_1,R_2$, any lines $l,m$, any points $a_1,a_2\from l$,
and any points $b_1,b_2\from m$ such that $a_1,b_1 \in R_1$ and $a_2,b_2 \in
R_2$ and $Q \preparallel R_1,R_2$.

\ind Suppose $a_1 \apart a_2$ and $Q \meets l$.

\iind By theorem~3.5(vi) $R_1 \meets l$,

\iind so since $a_1 \in R_1,l$ this gives $R_1 \meets_{a_1} l$,

\iind so $a_2 \out R_1$,

\iind so $R_1 \apart R_2$.

\iind By theorem~3.5(ii,iii,iv) $R_1 \preparallel R_2$ so $R_1 \parallel R_2$,

\iind so $b_1 \apart b_2$ and $b_2 \out R_1$,

\iind but $b_2 \in m$, so $m \liesout R_1$,

\iind so $R_1 \meets_{b_1} m$,

\iind so by theorem~3.5(vi) $Q \meets m$.

\ind This shows that $(a_1 \apart a_2 \and Q \meets l) \imp (b_1 \apart b_2
\and Q \meets m)$.

This shows that $\forall Q,R_1,R_2\ \forall l,m\ \forall a_1,a_2\from l\ \forall
b_1,b_2\from m\ (a_1,b_1 \in R_1 \and {a_2,b_2 \in R_2} \and {Q \preparallel
R_1,R_2} \imp ((a_1 \apart a_2 \and Q \meets l) \imp (b_1 \apart b_2 \and Q
\meets m)))$.

\medbreak

(ii)

Consider any planes $R_1,R_2,R_3$, any lines $l,m$, any points $a_1,a_2,a_3
\from l$ and $b_1,b_2,b_3 \from m$, such that $a_1,b_1 \in R_1$ and $a_2,b_2 \in
R_2$ and $a_3,b_3 \in R_3$ and ${R_1 \preparallel R_2,R_3}$ and $l \liesout
R_2$.

\ind Suppose $\B(a_1,a_2,a_3)$.

\iind Since $l \liesout R_2$ and $a_2 \in R_2,l$, we have $R_2 \meets_{a_2} l$,

\iind and since $a_1,a_3 \apart a_2$ and $a_1,a_3 \in l$ this gives $a_1,a_3
\out R_2$,

\iind so $R_1,R_3 \apart R_2$,

\iind so by theorem~3.5(ii,iii,iv) $R_1,R_3 \parallel R_2$,

\iind so $b_1,b_3 \out R_2$,

\iind so $m \liesout R_2$,

\iind so $R_2 \meets_{b_2} m$.

\iind Then
$$\eqqalign\quad{
b_1 &\sim_{R_2} a_1
&\text{by theorem~2.37(i), since $a_1,b_1 \in R_1 \parallel R_2$}\cr
&\simapart_{R_2} a_3
&\text{since $a_1,a_3 \out R_2$ and $a_2 \in R_2$ and $\B(a_1,a_2,a_3)$}\cr
&\sim_{R_2} b_3
&\text{by theorem~2.37(i), since $a_3,b_3 \in R_3 \parallel R_2$,}\cr
}$$

\iind so by theorem~2.19(ii) $b_1 \simapart_{b_2,m} b_3$,

\iind i.e., $\B(b_1,b_2,b_3)$.

\ind This shows that $\B(a_1,a_2,a_3) \imp \B(b_1,b_2,b_3)$.

This shows that $\forall R_1,R_2,R_3\ \forall l,m\ \forall a_1,a_2,a_3 \from l\
\forall b_1,b_2,b_3 \from m\ (a_1,b_1 \in R_1 \and a_2,b_2 \in R_2 \and a_3,b_3
\in R_3 \and {R_1 \preparallel R_2,R_3} \and l \liesout R_2 \imp
(\B(a_1,a_2,a_3) \imp \B(b_1,b_2,b_3)))$.

\medbreak

(iii)

Consider any planes $R_1,R_2,R_3$, any lines $l,m$, and any points $a_1,a_2,a_3
\from l$ and $b_1,b_2,b_3 \from m$, such that $a_1,b_1 \in R_1$ and $a_2,b_2 \in
R_2$ and $a_3,b_3 \in R_3$ and $R_1 \preparallel R_2,R_3$ and $l \liesout R_2$.

\ind Suppose $a_1 \sim_{a_2} a_3$.

\iind Since $l \liesout R_2$ and $a_2 \in R_2,l$, we have $R_2 \meets_{a_2} l$,

\iind and since $a_1,a_3 \apart a_2$ and $a_1,a_3 \in l$ this gives
$a_1,a_3 \out R_2$,

\iind so $R_1,R_3 \apart R_2$,

\iind so by theorem~3.5(ii,iii,iv) $R_1,R_3 \parallel R_2$,

\iind so $b_1,b_3 \out R_2$,

\iind so $m \liesout R_2$,

\iind so $R_2 \meets_{b_2} m$.

\iind Then
$$\eqqalign\quad{
b_1 &\sim_{R_2} a_1
&\text{by theorem~2.37(i), since $a_1,b_1 \in R_1 \parallel R_2$}\cr
&\sim_{R_2} a_3
&\text{by theorem~2.19(ii), since $a_1 \sim_{a_2,l} a_3$ and $R_2 \meets_{a_2}
l$}\cr
&\sim_{R_2} b_3
&\text{by theorem~2.37(i), since $a_3,b_3 \in R_3 \parallel R_2$,}\cr
}$$

\iind so by theorem~2.19(ii) $b_1 \sim_{b_2,m} b_3$,

\iind so $b_1 \sim_{b_2} b_3$.

\ind This shows that $a_1 \sim_{a_2} a_3 \imp b_1 \sim_{b_2} b_3$.

This shows that $\forall R_1,R_2,R_3\ \forall l,m\ \forall a_1,a_2,a_3 \from l\
\forall b_1,b_2,b_3 \from m\ (a_1,b_1 \in R_1 \and a_2,b_2 \in R_2 \and a_3,b_3
\in R_3 \and {R_1 \preparallel R_2,R_3} \and l \liesout R_2 \imp (a_1 \sim_{a_2}
a_3 \imp b_1 \sim_{b_2} b_3))$.

\medbreak

(iv)

Consider any planes $R_1,R_2$, any lines $l,m$, and any points $o \from l,m$ and
$a_1,a_2 \from l$ and $b_1,b_2 \from m$, such that $a_1,b_1 \in R_1$ and
$a_2,b_2 \in R_2$ and $R_1 \preparallel R_2$ and $l \liesout R_2$.

\ind Suppose $\B(a_1,a_2,o)$.

\iind We have $R_2 \meets_{a_2} l$,

\iind so $a_1,o \out R_2$ and so $R_1 \apart R_2$,

\iind so by theorem~3.5(iv) $R_1 \parallel R_2$,

\iind so $b_1 \out R_2$,

\iind so $m \liesout R_2$,

\iind so $R_2 \meets_{b_2} m$.

\iind Thus
$$\eqqalign\quad{
b_1 &\sim_{R_2} a_1
&\text{by theorem~2.37(i), since $b_1,a_1 \in R_1 \parallel R_2$} \cr
&\simapart_{R_2} o
&\text{since $a_1,o \out R_2$ and $a_2 \in R_2$ and $\B(a_1,a_2,o)$} \cr
}$$

\iind so by theorem~2.19(ii) $b_1 \simapart_{b_2,m} o$,

\iind i.e., $\B(b_1,b_2,o)$.

\ind This shows that $\B(a_1,a_2,o) \imp \B(b_1,b_2,o)$.

This shows that $\forall R_1,R_2\ \forall l,m\ \forall o\from l,m\ \forall
a_1,a_2 \from l\ \forall b_1,b_2 \from m\ (a_1,b_1 \in R_1 \and a_2,b_2 \in R_2
\and {R_1 \preparallel R_2} \and {l \liesout R_2} \imp (\B(a_1,a_2,o) \imp
\B(b_1,b_2,o)))$.

\medbreak

(v)

Consider any planes $R_1,R_2$, any lines $l,m$, and any points $o \from l,m$ and
$a_1,a_2 \from l$ and $b_1,b_2 \from m$, such that $a_1,b_1 \in R_1$ and
$a_2,b_2 \in R_2$ and $R_1 \preparallel R_2$ and $l \liesout R_2$.

\ind Then $R_2 \meets_{a_2} l$,

\ind so by theorem~3.5(vi) $R_1 \meets l$,

\ind so in fact $R_1 \meets_{a_1} l$.

\ind Suppose $a_1 \sim_o a_2$.

\iind Then $o \out R_1,R_2$,

\iind so $m \liesout R_2$,

\iind so $R_2 \meets_{b_2} m$.

\iind Since $b_1 \in R_1$ and $b_2 \in R_2$ and $o \out R_1,R_2$ we have $o
\apart b_1,b_2$,

\iind so $b_1 \sim_{om} b_2 \OR b_1 \simapart_{om} b_2$.

\iind Suppose $b_1 \simapart_{om} b_2$.

\iiind This means $\B(b_1,o,b_2)$,

\iiind so $b_1 \apart b_2$,

\iiind so since $R_2 \meets_{b_2} m$ this gives $b_1 \out R_2$,

\iiind so $R_1 \apart R_2$,

\iiind so by theorem~3.5(iv) $R_1 \parallel R_2$,

\iiind so $a_1 \apart a_2$,

\iiind so by axiom~2.6 $\B(a_1,o,a_2) \OR \B(a_1,a_2,o) \OR \B(a_2,a_1,o)$;

\iiind but since $a_1 \sim_o a_2$ we can rule out $\B(a_1,o,a_2)$,

\iiind so in fact $\B(a_1,a_2,o) \OR \B(a_2,a_1,o)$,

\iiind so by part~(iv) $\B(b_1,b_2,o) \OR \B (b_2,b_1,o)$,

\iiind so $b_1 \sim_o b_2$,

\iiind contrary to hypothesis.

\iind This rules out $b_1 \simapart_{om} b_2$.

\iind Thus in fact $b_1 \sim_{om} b_2$,

\iind so $b_1 \sim_o b_2$.

\ind This shows that $a_1 \sim_o a_2 \imp b_1 \sim_o b_2$.

This shows that $\forall R_1,R_2\ \forall l,m\ \forall o\from l,m\ \forall
a_1,a_2 \from l\ \forall b_1,b_2 \from m\ (a_1,b_1 \in R_1 \and a_2,b_2 \in R_2
\and {R_1 \preparallel R_2} \and {l \liesout R_2} \imp (a_1 \sim_o a_2 \imp b_1
\sim_o b_2))$.

\medbreak

(vi)

Consider any planes $R_1,R_2$, any lines $l,m$, and any points $o \from l,m$ and
$a_1,a_2 \from l$ and $b_1,b_2 \from m$, such that $a_1,b_1 \in R_1$ and
$a_2,b_2 \in R_2$ and $R_1 \preparallel R_2$ and $l \liesout R_2$.

\ind Then $R_2 \meets_{a_2} l$,

\ind so by theorem~3.5(vi) $R_1 \meets l$,

\ind so in fact $R_1 \meets_{a_1} l$.

\ind Suppose $\B(a_1,o,a_2)$.

\iind Then $o \out R_1,R_2$,

\iind so $m \liesout R_2$.

\iind Since $b_1 \in R_1$ and $b_2 \in R_2$ and $o \out R_1,R_2$ we have
$o \apart b_1,b_2$,

\iind so $b_1 \sim_{om} b_2 \OR b_1 \simapart_{om} b_2$,

\iind i.e., $b_1 \sim_o b_2 \OR \B(b_1,o,b_2)$.

\iind Suppose $b_1 \sim_o b_2$.

\iiind By part~(v) this implies $a_1 \sim_o a_2$,

\iiind contrary to hypothesis.

\iind This rules out $b_1 \sim_o b_2$.

\iind Thus in fact $\B(b_1,o,b_2)$.

\ind This shows that $\B(a_1,o,a_2) \imp \B(b_1,o,b_2)$.

This shows that $\forall R_1,R_2\ \forall l,m,\ \forall o\from l,m\ \forall
a_1,a_2\from l\ \forall b_1,b_2\from m\ (a_1,b_1 \in R_1 \and a_2,b_2\from R_2
\and R_1 \preparallel R_2 \and l \liesout R_2 \imp (\B(a_1,o,a_2) \imp
\B(b_1,o,b_2)))$. \qed }

\theorem 3.10.

\item{(i)} $\forall P\ \forall l,m,n,n_1,n_2\liesin P\ \forall a_1,a_2\from
l\ \forall b_1,b_2\from m\ (a_1,b_1 \in n_1 \and a_2,b_2 \in n_2 \and n
\preparallel n_1,n_2 \imp ({a_1 \apart a_2} \and n \meets l) \imp (b_1 \apart
b_2 \and n \meets m))$

\item{(ii)} $\forall P\ \forall l,m,n_1,n_2,n_3 \liesin P\ \forall
a_1,a_2,a_3 \from l\ \forall b_1,b_2,b_3 \from m\ (a_1,b_1 \in n_1 \and a_2,b_2
\in n_2 \and {a_3,b_3 \in n_3} \and n_1 \preparallel n_2,n_3 \and l \apart n_2
\imp (\B(a_1,a_2,a_3) \imp \B(b_1,b_2,b_3)))$

\item{(iii)} $\forall P\ \forall l,m,n_1,n_2,n_3 \liesin P\ \forall a_1,a_2,a_3
\from l\ \forall b_1,b_2,b_3 \from m\ (a_1,b_1 \in n_1 \and a_2,b_2 \in n_2 \and
{a_3,b_3 \in n_3} \and n_1 \preparallel n_2,n_3 \and l \apart n_2 \imp (a_1
\sim_{a_2} a_3 \imp b_1 \sim_{b_2} b_3))$

\item{(iv)} $\forall P\ \forall l,m,n_1,n_2 \liesin P\ \forall o\from l,m\
\forall a_1,a_2 \from l\
\forall b_1,b_2 \from m\ (a_1,b_1 \in n_1 \and a_2,b_2 \in n_2 \and {n_1
\preparallel n_2} \and {l \apart n_2} \imp
(\B(a_1,a_2,o) \imp \B(b_1,b_2,o)))$

\item{(v)} $\forall P\ \forall l,m,n_1,n_2 \liesin P\ \forall o\from l,m\
\forall a_1,a_2 \from l\
\forall b_1,b_2 \from m\ (a_1,b_1 \in n_1 \and a_2,b_2 \in n_2 \and {n_1
\preparallel n_2} \and {l \apart n_2} \imp
(a_1 \sim_o a_2 \imp b_1 \sim_o b_2))$

\item{(vi)} $\forall P\ \forall l,m,n_1,n_2 \liesin P\ \forall o\from l,m\
\forall a_1,a_2 \from l\
\forall b_1,b_2 \from m\ (a_1,b_1 \in n_1 \and a_2,b_2 \in n_2 \and {n_1
\preparallel n_2} \and {l \apart n_2} \imp
(\B(a_1,o,a_2) \imp \B(b_1,o,b_2)))$

\indentedlayout{

\proof

(i)

Consider any plane $P$, any lines $l,m,n,n_1,n_2 \liesin P$, and any points
$a_1,a_2\from l$ and $b_1,b_2\from m$ such that $a_1,b_1 \in n_1$ and $a_2,b_2
\in n_2$ and $n \preparallel n_1, n_2$.

\ind By theorem~1.19(ii) choose a plane $Q$ such that $P \meets_n Q$.

\ind Then by theorem~3.6(viii) $Q \preparallel n_1, n_2$,

\ind so by theorem~3.8(iii) choose the planes $R_1,R_2$ such that $n_1 \liesin
R_1$ and $n_2 \liesin R_2$ and $Q \preparallel R_1,R_2$.

\ind Then $a_1,b_1 \in R_1$ and $a_2,b_2 \in R_2$.

\ind Since $Q \meets_n P$ and $l,m \liesin P$,
theorem~2.36(i) gives $n \meets l \iff Q \meets l$ and $n \meets m \iff Q \meets
m$.

\ind Then by theorem~3.9(i) $({a_1 \apart a_2} \and n \meets l) \imp (b_1 \apart
b_2 \and n \meets m)$.

This proves part~(i).

\medbreak

(ii,iii)

Consider any plane $P$, any lines $l,m,n_1,n_2,n_3 \liesin P$, and any points
$a_1,a_2,a_3 \from l$ and $b_1,b_2,b_3 \from m$ such that $a_1,b_1 \in n_1$ and
$a_2,b_2 \in n_2$ and $a_3,b_3 \in n_3$ and $n_1 \preparallel n_2,n_3$ and $l
\apart n_2$.

\ind By theorem~1.19(ii) choose a plane $R_2$ such that $P \meets_{n_2} R_2$.

\ind Then by theorem~3.6(viii) $R_2 \preparallel n_1,n_3$,

\ind so by theorem~3.8(iii) choose the planes $R_1,R_3$ such that $n_1 \liesin
R_1$ and $n_3 \liesin R_3$ and $R_2 \preparallel R_1,R_3$.

\ind Then $a_1,b_1 \in R_1$ and $a_2,b_2 \in R_2$ and $a_3,b_3 \in R_3$.

\ind Since $P \meets_{n_2} R_2$ and $l \apart n_2$
theorem~1.19(iii) gives $l \liesout P;R_2$,

\ind but $l \liesin P$, so in fact $l \liesout R_2$.

\ind Then by theorem~3.9(ii,iii) $\B(a_1,a_2,a_3) \imp \B(b_1,b_2,b_3)$ and
$a_1 \sim_{a_2} a_3 \imp b_1 \sim_{b_2} b_3$.

This proves parts~(ii,iii).

\medbreak

(iv,v,vi) are proved from theorem~3.9(iv,v,vi) in just the same way. \qed }

\subhead{3.3. Desargues' theorem}
Consider two triangles $\triangle abc$ and $\triangle{a'}{b'}{c'}$ with
contralinear vertices. Suppose the corresponding pairs of edges meet at three
points: $ab \meets_{d_1} a'b'$ and $bc \meets_{d_2} b'c'$ and $ca \meets_{d_3}
c'a'$. The corresponding pairs of vertices define three lines, $aa'$, $bb'$ and
$cc'$. If $aa',bb',cc'$ have a point $o$ in common then the points $d_1,d_2,d_3$
are collinear, and conversely. This is Desargues' theorem; it is the key to the
theory of vectors and proportion.

The best setting for Desargues' theorem is projective geometry, for the theorem
still holds when $d_1,d_2,d_3,o$ are points at infinity, i.e., some of the lines
are parallel. We do not have the concept of points at infinity here, so we shall
have to distinguish many cases, according to whether lines meet or are parallel.
Instead of saying \ic{the lines $aa',bb',cc'$ have a point $o$ in common,
possibly at infinity} we shall have to say \ic{$\exists o\ o \in aa',bb',cc' \OR
aa' \parallel bb',cc'$}.

Desargues' theorem is normally considered a theorem of plane geometry, i.e., it
is assumed that the two triangles lie on one plane; but it is necessary to
resort to the third dimension to prove it. I shall state the theorems in the
most general three-dimensional form where possible: I shall not assume that $abc
= a'b'c'$ or $abc \apart a'b'c'$ unless I have to.

As usual I shall state the theorems in as positive a form as possible; in some
cases the desired form is the contrapositive of this.

First we need four preliminary theorems.

\theorem 3.11.

\item{(i)} $\forall P\ \forall l,m \liesin P\ \forall d\from l,m\ \forall a
\from P\sm m\ \forall^\# b,c \from l\ ((a \apart b \and ab \meets m) \OR (a
\apart c \and ac \meets m))$

\item{(ii)} $\forall P\ \forall l,m \liesin P\ \forall d\from l,m\
\forall a \from P\sm m\
\forall^\# b_1,\ldots b_n \from l\ \bigvee_{i=1}^n\ \bigwedge_{j=1}^n\ (j \ne i \imp a \apart b_j \and ab_j \meets m)$

\item{(iii)} $\forall P_1,\ldots P_r\ \forall l \liesin P_1,\ldots P_r\ \forall
m_1 \liesin P_1 \ldots \forall m_r \liesin P_r\ \forall d_1\from
l,m_1\ldots\forall d_r\from l,m_r\ \newline {\forall a_1 \from P_1\sm m_1}
\ldots \forall a_r\from P_r\sm m_r\ \exists^\infty b\from l\ (a_1,\ldots a_r
\apart b \and a_1b \meets m_1 \and \cdots \and a_rb \meets m_r)$

\medskip\f
(Recall that $a \in P\sm m$ means $a \in P \and a \out m$.)

\indentedlayout{

\proof

(i)

Consider any plane $P$, any lines $l,m \liesin P$, any point $d\from l,m$, any
point $a \from P\sm m$, and any separate points $b,c\from l$.

\ind Since $a \out m$ we have $a \out l \OR l \apart m$.

\ind Suppose $a \out l$.

\iind Then $a \apart b,c$ and $b,c \in l \liesin P$, so $ab,ac \liesin P$.

\iind Also $a \out l = bc$, so $b \out ac$, so $ab \apart ac$, so $ab \meets_a
ac$.

\iind Then by Euclidean axiom~3.2 $ab \meets m \OR m \meets ac$.

\ind This shows that $a \out l \imp a \apart b,c \and ab;ac \meets m$.

\ind Suppose $l \apart m$.

\iind Since $d \in l,m$ this gives $l \meets_d m$.

\iind Since $b \apart c$ we have $b \apart a \OR a \apart c$.

\iind Suppose $b \apart a$.

\iiind By theorem~2.33(v) $l \apart ab \OR ab \meets m$.

\iiind If $l \apart ab$ then since $b \in l$ we have $a \out l$, so, as just
shown, $a \apart c$ and $ab;ac \meets m$.

\iiind Thus in both cases $ab \meets m \OR (a \apart c \and ac \meets m)$.

\iind This shows that $b \apart a \imp ab \meets m \OR (a \apart c \and ac
\meets m)$.

\iind Similarly $a \apart c \imp (a \apart b \and ab \meets m) \OR ac \meets m$.

\iind Thus in both cases $(a \apart b \and ab \meets m) \OR (a \apart c \and ac
\meets m)$.

\ind This shows that $l \apart m \imp (a \apart b \and ab \meets m) \OR (a
\apart c \and ac \meets m)$.

\ind Thus in both cases $(a \apart b \and ab \meets m) \OR (a \apart c \and ac
\meets m)$.

This shows that $\forall P\ \forall l,m \liesin P\ \forall d\from l,m\ \forall a
\from P\sm m\ \forall^\# b,c \from l\ ((a \apart b \and ab \meets m) \OR (a
\apart c \and ac \meets m))$.

\medbreak

(ii)

Consider any plane $P$, any lines $l,m \liesin P$, any point $d \from l,m$, any
point $a \from P\sm m$, and any separate points $b_1,\ldots b_n \from l$.

\ind Define an inductive hypothesis $P_k$, for $k:\set{1,\ldots n}$, as
\newline
$\bigvee_{i=1}^k\ \bigwedge_{j=1}^k\ ({j \ne i} \imp a
\apart b_j \and ab_j \meets m)$.

\ind Then $P_1$ is vacuously true.

\ind Consider any $k:\set{1,\ldots n-1}$ such that $P_k$ holds.

\iind Thus choose $i:\set{1,\ldots k}$ such that $\bigwedge_{j=1}^k\ (j
\ne i \imp a \apart b_j \and ab_j \meets m)$.

\iind By part~(i), $(a \apart b_i \and ab_i \meets m) \OR (a \apart
b_{k+1} \and ab_{k+1} \meets m)$.

\iind If $a \apart b_i \and ab_i \meets m$, choose $i' = k+1$; if $a \apart
b_{k+1} \and ab_{k+1} \meets m$, choose $i'=i$.

\iind Then $\bigwedge_{j=1}^{k+1}\ (j \ne i' \imp a \apart b_j \and ab_j
\meets m)$.

\iind Thus $P_{k+1}$ holds.

\ind This shows that $\forall k:\set{1,\ldots n-1}\ (P_k \imp P_{k+1})$.

\ind Hence by induction $P_n$ holds.

This shows that $\forall P\ \forall l,m \liesin P\ \forall d\from l,m\ \forall a
\from P\sm m\ \forall^\# b_1,\ldots b_n \from l\ \bigvee_{i=1}^n\
\bigwedge_{j=1}^n\ (j \ne i \imp \newline a \apart b_j \and ab_j \meets
m)$.

\medbreak

(iii)

Consider any planes $P_1,\ldots P_r$, any line $l \liesin P_1,\ldots P_r$, any
lines ${m_1 \liesin P_1},\ldots\allowbreak {m_r \liesin P_r}$, any points
$d_1\from l,m_1, \ldots\ d_r \from l,m_r$, and any points $a_1 \from {P_1\sm
m_1},\ldots {a_r \from P_r\sm m_r}$.

\ind Define an inductive hypothesis $P_{NK}$, for any $N:\Z^+$ and
$K:\set{1,\ldots r}$, as $\exists^\# b_1,\ldots b_N\from l\ \bigwedge_{n=1}^N
\bigwedge_{k=1}^K (a_k \apart b_n \and a_kb_n \meets m_k)$.

\ind Consider any $N:\Z^+$.

\iind By theorem~2.7(i) choose separate points $c_1,\ldots c_{N+1} \from l$.

\iind By part~(ii) choose $i:\set{1,\ldots N+1}$ such that
$\bigwedge_{j=1}^{N+1}\ (j \ne i \imp a_1 \apart c_j \and a_1c_j \meets m_1)$.

\iind Choose the points $b_1,\ldots b_N$ as $c_1,\ldots, \widehat{c_i},\ldots
c_{N+1}$.

\iind This gives $\exists^\# b_1,\ldots b_N\from l\ \bigwedge_{n=1}^N (a_1
\apart b_n \and a_1b_n \meets m_1)$, i.e., $P_{N1}$.

\ind This shows that $\forall N:\Z^+\ P_{N1}$.

\ind Consider any $N:\Z^+$ and $K:\set{1,\ldots r-1}$ such that $P_{N+1,K}$
holds.

\iind Thus choose separate points $b_1,\ldots b_{N+1}\from l$ such that \newline
$\bigwedge_{n=1}^{N+1} \bigwedge_{k=1}^K (a_k \apart b_n \and a_kb_n \meets
m_k)$.

\iind By part~(ii) choose $i:\set{1,\ldots N+1}$ such that
$\bigwedge_{j=1}^{N+1}\ (j \ne i \imp a_{K+1} \apart b_j \and a_{K+1}b_j \meets
m_{K+1})$.

\iind Choose the points $b'_1,\ldots b'_N$ as $b_1,\ldots, \widehat{b_i},\ldots
b_{N+1}$.

\iind This gives $\bigwedge_{n=1}^N \bigwedge_{k=1}^{K+1} (a_k \apart
b'_n \and a_kb'_n \meets m_k)$.

\iind Thus $P_{N,K+1}$ holds.

\ind This shows that $\forall N:\Z^+\ \forall K:\set{1,\ldots r-1}\ (P_{N+1,K} \imp P_{N,K+1})$.

\ind Hence by induction $\forall N:\Z^+\ P_{Nr}$,

\ind i.e., $\exists^\infty b\from l\ (a_1,\ldots a_r \apart b \and a_1b \meets
m_1 \and \cdots \and a_rb \meets m_r)$.

This shows that $\forall P_1,\ldots P_r\ \forall l \liesin P_1,\ldots P_r\
\forall m_1 \liesin P_1 \ldots {\forall m_r \liesin P_r}\ \forall d_1\from
l,m_1\ldots\newline{\forall d_r\from l,m_r}\ {\forall a_1 \from P_1\sm m_1}
\ldots \forall a_r\from P_r\sm m_r\ \exists^\infty b\from l\ (a_1,\ldots a_r
\apart b \and a_1b \meets m_1 \and \cdots \and a_rb \meets m_r)$. \qed }

\theorem 3.12.

\item{} $\forall^\text{cl} a,b,c\ \forall^\text{cl} a',b',c'\ \forall d_1,
d_2\ (b \apart b' \and ab \meets_{d_1} a'b' \and bc \meets_{d_2} b'c' \imp
\newline d_1 \apart d_2 \and d_1d_2 \liesin abc,a'b'c')$

\indentedlayout{

\proof

Consider any contralinear points $a,b,c$ and contralinear points $a',b',c'$ and
points $d_1,d_2$ such that $b \apart b'$ and $ab \meets_{d_1} a'b'$ and $bc
\meets_{d_2} b'c'$.

\ind Since $b \apart b'$ we have $b \apart d_1 \OR d_1 \apart b'$,

\ind so, since $ab \meets_b bc$ and $a'b' \meets_{b'} b'c'$, this gives
$d_1 \out ab;bc;a'b';b'c'$,

\ind but $d_1 \in ab,a'b'$, so in fact $d_1 \out bc;b'c'$,

\ind but $d_2 \in bc,b'c'$, so $d_1 \apart d_2$.

\ind Also $d_1 \in ab \liesin abc$ and $d_1 \in a'b' \liesin a'b'c'$ and $d_2
\in bc \liesin abc$ and $d_2 \in b'c' \liesin a'b'c'$,

\ind so $d_1d_2 \liesin abc,a'b'c'$.

This shows that $\forall^\text{cl} a,b,c\ \forall^\text{cl} a',b',c'\ \forall
d_1, d_2\ (b \apart b' \and ab \meets_{d_1} a'b' \and bc \meets_{d_2} b'c' \imp
d_1 \apart d_2 \and d_1d_2 \liesin abc,a'b'c')$. \qed }

\theorem 3.13.

\item{} $\forall^\text{cl} a,b,c\ \forall^\text{cl} a',b',c'\ (a \apart a' \and
b \apart b' \and c \apart c' \and ab \apart a'b' \and {bc \apart b'c'} \and ca
\apart c'a' \and (\exists o\ o\from aa',bb',cc'\OR aa' \parallel bb',cc') \imp
\apart\!(aa',bb',cc') \and \exists Q\ ab,a'b' \liesin Q \and \exists Q\ bc,b'c'
\liesin Q \and \exists Q\ ca,c'a' \liesin Q)$

\indentedlayout{

\proof

Consider any contralinear points $a,b,c$ and any contralinear points $a',b',c'$
such that $a \apart a'$ and $b \apart b'$ and $c \apart c'$ and $ab \apart a'b'$
and $bc \apart b'c'$ and $ca \apart c'a'$ and $\exists o\ o\from aa',bb',cc'\OR
aa' \parallel bb',cc'$.

\ind Since $ab \apart a'b'$ theorem~1.6 gives $aa' \apart bb'$,

\ind and similarly $bb' \apart cc'$ and $cc' \apart aa'$.

\ind (So if $aa' \parallel bb',cc'$ then $bb' \parallel cc'$ too.)

\ind Suppose $\exists o\ o \in aa',bb',cc'$.

\iind Then $aa' \meets bb'$,

\iind so by theorem~1.19(iv) $\exists Q\ aa',bb' \liesin Q$.

\ind This shows that $\exists o\ o \in aa',bb',cc' \imp \exists Q\ aa',bb'
\liesin Q$.

\ind If $aa' \parallel bb'$ then by definition $\exists Q\ aa',bb' \liesin Q$.

\ind This in either case $\exists Q\ aa',bb' \liesin Q$.

\ind For any such plane $Q$, we have $a,a',b,b' \in Q$, so $ab,a'b' \liesin Q$.

\ind Thus $\exists Q\ ab,a'b' \liesin Q$.

\ind Similarly $\exists Q\ bc,b'c' \liesin Q$ and $\exists Q\ ca,c'a' \liesin
Q$.

This shows that $\forall^\text{cl} a,b,c\ \forall^\text{cl} a',b',c'\ (a \apart
a' \and b \apart b' \and c \apart c' \and ab \apart a'b' \and {bc \apart b'c'}
\and ca \apart c'a' \and (\exists o\ o\from aa',bb',cc'\OR aa' \parallel
bb',cc') \imp \apart\!(aa',bb',cc') \and \exists Q\ ab,a'b' \liesin Q \and
\exists Q\ bc,b'c' \liesin Q \and \exists Q\ ca,c'a' \liesin Q)$. \qed }

\theorem 3.14.

{\raggedright

\item{} $\forall^\text{cl} a,b,c\ \forall^\text{cl} a',b',c'\ (a \apart a'
\and b \apart b' \and c \apart c' \and ab \apart a'b' \and {bc \apart b'c'}
\and ca \apart c'a' \and (\exists o\ o\from aa',bb',cc'\OR aa' \parallel
bb',cc') \imp \newline {\exists P'' \apart abc,a'b'c'}\ \exists^\text{cl}
a'',b'',c'' \from P''\ \exists e,e' \out abc,a'b'c'\ ({a,a' \apart a''} \and
{b,b' \apart b''} \and c,c' \apart c'' \and {ab,a'b' \apart a''b''} \and bc,b'c'
\apart b''c'' \and ca,c'a' \apart c''a'' \and {abe \meets_{a''b''} a'b'e'} \and
bce \meets_{b''c''} b'c'e' \and {cae \meets_{c''a''} c'a'e'}))$

}

\indentedlayout{

\proof

Consider any contralinear points $a,b,c$ and any contralinear points $a',b',c'$
such that $a \apart a'$ and $b \apart b'$ and $c \apart c'$ and $ab \apart a'b'$
and $bc \apart b'c'$ and $ca \apart c'a'$ and $\exists o\ o\from aa',bb',cc'\OR
aa' \parallel bb',cc'$.

\ind Define the planes $P \equiv abc$ and $P' \equiv a'b'c'$.

\ind Then $ab,bc,ca \liesin P$ and $a'b',b'c',c'a' \liesin P'$.

\ind By theorem~3.13 $\apart\!(aa',bb',cc')$; also, choose planes $Q_1,Q_2,Q_3$
such that $ab, a'b' \liesin Q_1$ and $bc,b'c' \liesin Q_2$ and $ca,c'a' \liesin
Q_3$.

\ind By theorem~2.10(i) choose a point $e \out P,P',Q_1,Q_2,Q_3$.

\ind Then $e \out ab,bc,ca$,

\ind so $abe \apart Q_1$,

\ind but $ab \liesin abe,Q_1$, so $abe \meets_{ab} Q_1$.

\ind Similarly $bce \meets_{bc} Q_2$ and $cae \meets_{ca} Q_3$.

\ind Also $aa' \liesin Q_1$ and $bb' \liesin Q_2$ and $cc' \liesin Q_3$,

\ind so $e \out aa',bb',cc'$, so $e \apart a,b,c$ and $a' \out ae$ and $b'
\out be$ and $c' \out ce$.

\ind Suppose $\exists o\ o \in aa',bb',cc'$.

\iind Choose such a point $o$.

\iind Since $e \out aa'$ this gives $o \apart e$.

\iind Choose a line $m \equiv oe$.

\iind Then $o \in aa' \liesin aa'e$, so $m \liesin aa'e$.

\iind Similarly $m \liesin bb'e,cc'e$.

\iind Thus $\exists m\ e \in m \liesin aa'e,bb'e,cc'e$.

\ind This shows that $\exists o\ o \in aa',bb',cc' \imp
\exists m\ e \in m \liesin aa'e,bb'e,cc'e$.

\ind Suppose $aa' \parallel bb',cc'$.

\iind By axiom~3.1 choose a line $m$ such that $e \in m$ and $m \parallel aa'$.

\iind Since $e \out bb',cc'$ we have $m \apart bb',cc'$,

\iind so by theorem~3.2(i) $m \parallel bb',cc'$.

\iind Since $e \in aa'e,m$ and $m \parallel aa'$ and $aa' \liesin aa'e$,
theorem~2.36(viii) gives $m \liesin aa'e$.

\iind Similarly $m \liesin bb'e,cc'e$.

\iind Thus $\exists m\ e \in m \liesin aa'e,bb'e,cc'e$.

\ind This shows that $aa' \parallel bb',cc' \imp \exists m\ e \in m \liesin
aa'e,bb'e,cc'e$.

\ind Thus in both cases $\exists m\ e \in m \liesin aa'e,bb'e,cc'e$.

\ind Choose such a line $m$.

\ind Since $m \liesin aa'e,bb'e,cc'e$ and $ae \liesin aa'e$ and $be \liesin
bb'e$ and $ce \liesin cc'e$ and $e \in m,ae,be,ce$ and $a' \in aa'e\sm ae$ and
$b' \in bb'e\sm be$ and $c' \in cc'e\sm ce$, theorem~3.11(iii) gives
$\exists^\infty e'\from m\ (a',b',c' \apart e' \and a'e' \meets ae \and b'e'
\meets be \and c'e' \meets ce)$,

\ind so by theorem~0.6 choose six separate points
$e'_1,e'_2,e'_3,e'_4,e'_5,e'_6 \from m$ such that $e'_1,e'_2,e'_3,e'_4,e'_5,e'_6
\apart a',b',c',e$ and $a'e'_1,a'e'_2,a'e'_3, a'e'_4,a'e'_5,a'e'_6 \meets ae$
and $b'e'_1,b'e'_2,b'e'_3,b'e'_4,b'e'_5,b'e'_6 \meets be$ and
$c'e'_1,c'e'_2,c'e'_3, c'e'_4,c'e'_5,c'e'_6 \meets ce$.

\ind Since $e \in m$ but $e \out P,P',aa',bb',cc'$ we have $m \liesout P,P'$
and $m \apart aa',bb',cc'$,

\ind so by theorem~2.8(ii) choose five of the points
$e'_1,e'_2,e'_3,e'_4,e'_5,e'_6$ that lie outside $P$, and four of those that
also lie outside $P'$,

\ind and by theorem~2.8(i) choose three of these points that also lie outside
$aa'$, and two of those that also lie outside $bb'$, and one of those -- call it
$e'$ -- that also lies outside $cc'$.

\ind Thus $e' \out P,P',aa',bb',cc'$ and $e' \in m$ and $e' \apart a',b',c',e$
and $a'e' \meets ae$ and $b'e' \meets be$ and $c'e' \meets ce$.

\ind Since $e' \out P'$ we also have $e' \out a'b',b'c',c'a'$.

\ind Choose the points $a'',b'',c''$ such that
$a'e' \meets_{a''} ae$ and $b'e' \meets_{b''} be$ and $c'e' \meets_{c''} ce$.

\ind Now $a \out be$, so $ae \apart be$, so $ae \meets_e be$,

\ind and similarly $a'e' \meets_{e'} b'e'$.

\ind Since $e \apart e'$ we have $e \apart a'' \OR a'' \apart e'$,

\ind so $a'' \out ae;be;a'e';b'e'$.

\ind But we know $a'' \in ae,a'e'$, so in fact $a'' \out be;b'e'$,

\ind so $a'' \apart b''$.

\ind Similarly $b'' \apart c''$ and $c'' \apart a''$.

\ind Also $a'' \in ae \liesin abe$ and $b'' \in be \liesin abe$,
so $a''b'' \liesin abe$,

\ind and similarly $a'' \in a'e' \liesin a'b'e'$ and $b'' \in b'e' \liesin
a'b'e'$, so $a''b'' \liesin a'b'e'$.

\ind Since $ab \apart a'b'$ we have $a';b' \out ab$,

\ind so since $abe \meets_{ab} Q_1$ and $a',b' \in Q_1$ this gives $a';b' \out
abe$,

\ind so $abe \apart a'b'e'$.

\ind Thus $abe \meets_{a''b''} a'b'e'$.

\ind Similarly $bce \meets_{b''c''} b'c'e'$ and $cae \meets_{c''a''} c'a'e'$.

\ind Since $c'' \apart a''$ we have $c'' \apart e \OR e \apart a''$.

\ind Suppose $c'' \apart e$.

\iind Since $e \out P = abc$ we have $c \out abe$,

\iind so $ce \liesout abe$, so $ce \meets_e abe$,

\iind but $c'' \in ce$, so $c'' \out abe \contains a''b''$, i.e., $c'' \out
a''b''$, i.e., $a'',b'',c''$ are contralinear.

\ind This shows that $c'' \apart e \imp a'',b'',c'' \cl$.

\ind Similarly $e \apart a'' \imp a'',b'',c'' \cl$.

\ind Thus in both cases $a'',b'',c''$ are contralinear.

\ind Choose the plane $P'' \equiv a''b''c''$.

\ind Since $e' \out aa'$ we have $a \out a'e'$, whereas $a'' \in a'e'$,

\ind so $a \apart a''$.

\ind Since $e \out P$ we have $ae \liesout P$, so $ae \meets_a P$,

\ind but $a'' \in ae$, so $a'' \out P$.

\ind Similarly $b \apart b''$ and $c \apart c''$ and $b'',c'' \out P$.

\ind Since $a'' \out P \contains ab$ we also have $ab \apart a''b''$.

\ind Similarly $bc \apart b''c''$ and $ca \apart c''a''$.

\ind Similarly, swapping primed and unprimed variables, $a' \apart a''$ and $b'
\apart b''$ and $c' \apart c''$ and $a'',b'',c'' \out P'$ and $a'b' \apart
a''b''$ and $b'c' \apart b''c''$ and $c'a' \apart c''a''$.

\ind Since $a'' \out P,P'$ we have $P'' \apart P,P'$.

\ind Thus $\exists P'' \!\apart\! P,P'\ \exists^\text{cl} a'',b'',c'' \from P''\
\exists e,e' \out P,P'\ ({a,a' \apart a''} \and {b,b' \apart b''} \and c,c'
\apart c'' \and ab,a'b' \apart a''b'' \and bc,b'c' \apart b''c'' \and ca,c'a'
\apart c''a'' \and {abe \meets_{a''b''} a'b'e'} \allowbreak \and bce
\meets_{b''c''} b'c'e' \and cae \meets_{c''a''} c'a'e')$.

This shows that $\forall^\text{cl} a,b,c\ \forall^\text{cl} a',b',c'\ (a \apart
a' \and b \apart b' \and c \apart c' \and ab \apart a'b' \and {bc \apart b'c'}
\and ca \apart c'a' \and (\exists o\ o\from aa',bb',cc'\OR aa' \parallel
bb',cc') \imp {\exists P'' \apart abc,a'b'c'}\ \exists^\text{cl} a'',b'',c''
\from P''\ \exists e,e' \out abc,a'b'c'\ ({a,a' \apart a''} \and {b,b' \apart
b''} \and c,c' \apart c'' \and ab,a'b' \apart a''b'' \and bc,b'c' \apart b''c''
\and ca,c'a' \apart c''a'' \and {abe \meets_{a''b''} a'b'e'} \allowbreak \and
bce \meets_{b''c''} b'c'e' \and cae \meets_{c''a''} c'a'e'))$. \qed }

\bigbreak\f
The next theorem is the typical case of Desargues' theorem, in which the points
$d_1,d_2,d_3$ are ordinary points; the point $o$ may be an ordinary point or a
point at infinity (in which case the lines $aa',bb',cc'$ are parallel).

\theorem 3.15.

\item{(i)} $\forall^\# P,P'\ \forall^\text{cl} a,b,c\from P\ \forall^\text{cl}
a',b',c'\from P'\ (a \apart a' \and b \apart b' \and c \apart c' \imp \newline
\forall d_1,d_2,d_3\ (ab \meets_{d_1} a'b' \and bc \meets_{d_2} b'c' \and ca
\meets_{d_3} c'a' \imp \exists l\ d_1,d_2,d_3 \in l))$

\item{(ii)} $\forall^\text{cl} a,b,c\ \forall^\text{cl} a',b',c'\ (a \apart a'
\and b \apart b' \and c \apart c' \and ({\exists o\ o \in aa',bb',cc'} \OR aa'
\parallel bb',cc') \imp \forall d_1,d_2,d_3\ ( ab \meets_{d_1} a'b' \and bc
\meets_{d_2} b'c' \and ca \meets_{d_3} c'a' \imp \newline
\exists l\ d_1,d_2,d_3 \in l))$

\indentedlayout{

\proof

(i)

Consider any separate planes $P,P'$, any contralinear points $a,b,c\from P$ and
contralinear points $a',b',c'\from P'$ such that $a \apart a'$ and $b \apart b'$
and $c \apart c'$, and any points $d_1,d_2,d_3$ such that $ab \meets_{d_1} a'b'$
and $bc \meets_{d_2} b'c'$ and $ca \meets_{d_3} c'a'$.

\ind Then $ab,bc,ca \liesin P$ and $a'b',b'c',c'a' \liesin P'$,

\ind so $d_1,d_2,d_3 \in P,P'$.

\ind Choose the line $l$ such that $P \meets_l P'$.

\ind Then $d_1,d_2,d_3 \in l$.

\ind Thus $\exists l\ d_1,d_2,d_3 \in l$.

This shows that $\forall^\# P,P'\ \forall^\text{cl} a,b,c\from P\
\forall^\text{cl} a',b',c'\from P'\ (a \apart a' \and b \apart b' \and c \apart
c' \imp \newline \forall d_1,d_2,d_3\ (ab \meets_{d_1} a'b' \and bc \meets_{d_2}
b'c' \and ca \meets_{d_3} c'a' \imp \exists l\ d_1,d_2,d_3 \in l))$.

\medbreak

(ii)

Consider any contralinear points $a,b,c$ and contralinear points $a',b',c'$ such
that $a \apart a'$ and $b \apart b'$ and $c \apart c'$ and $\exists o\ {o \in
aa',bb',cc'} \OR aa' \parallel bb',cc'$, and any points $d_1,d_2,d_3$ such that
$ab \meets_{d_1} a'b'$ and $bc \meets_{d_2} b'c'$ and $ca \meets_{d_3} c'a'$.

\ind By theorem~3.14 choose a plane $P'' \apart abc,a'b'c'$, contralinear
points $a'',b'',c'' \from P''$, and points $e,e' \out abc,a'b'c'$, such that
${a,a' \apart a''}$ and ${b,b' \apart b''}$ and $c,c' \apart c''$ and $ab,a'b'
\apart a''b''$ and $bc,b'c' \apart b''c''$ and $ca,c'a' \apart c''a''$ and ${abe
\meets_{a''b''} a'b'e'}$ and $bce \meets_{b''c''} b'c'e'$ and $cae
\meets_{c''a''} c'a'e'$.

\ind Since $ab \meets_{d_1} a'b'$ we have $d_1 \in ab \liesin abe$ and $d_1
\in a'b' \liesin a'b'e'$,

\ind so since $abe \meets_{a''b''} a'b'e'$ this gives $d_1 \in a''b''$.

\ind Thus $ab \meets_{d_1} a''b''$.

\ind Similarly $bc \meets_{d_2} b''c''$ and $ca \meets_{d_3} c''a''$.

\ind Hence we can apply part~(i) to the points $a,b,c$ and $a'',b'',c''$,
giving $\exists l\ d_1,d_2,d_3 \in l$.

This shows that $\forall^\text{cl} a,b,c\ \forall^\text{cl} a',b',c'\ (a \apart
a' \and b \apart b' \and c \apart c' \and ({\exists o\ o \in aa',bb',cc'} \OR
aa' \parallel bb',cc') \imp \forall d_1,d_2,d_3\ (ab \meets_{d_1} a'b' \and bc
\meets_{d_2} b'c' \and ca \meets_{d_3} c'a' \imp \exists l\ d_1,d_2,d_3 \in
l))$. \qed }

\bigbreak\f
Next we want to treat the case where one of the points, say $d_3$, is at
infinity.

\theorem 3.16.

\item{(i)} $\forall^\# P,P'\ \forall^\text{cl} a,b,c\from P\ \forall^\text{cl}
a',b',c'\from P'\ (a \apart a' \and b \apart b' \and c \apart c' \and ca \apart
c'a' \and \exists Q\ ca,c'a' \liesin Q \imp \forall l\ \forall d_1,d_2\from l\
\forall d_3\ (ab \meets_{d_1} a'b' \and bc \meets_{d_2} b'c' \and ca
\meets_{d_3} l \imp {ca \meets_{d_3} c'a'}))$

\item{(ii)} $\forall^\text{cl} a,b,c\ \forall^\text{cl} a',b',c'\ (a \apart a'
\and b \apart b' \and c \apart c' \and ca \apart c'a' \and ({\exists o\ o \in
aa',bb',cc'} \OR aa' \parallel bb',cc') \imp \forall l\ \forall d_1,d_2\from l\
\forall d_3\ (ab \meets_{d_1} a'b' \and {bc \meets_{d_2} b'c'} \and ca
\meets_{d_3} l \imp ca \meets_{d_3} c'a'))$

\indentedlayout{

\proof

(i)

Consider any separate planes $P,P'$, any contralinear points $a,b,c\from P$ and
contralinear points $a',b',c'\from P'$ such that $a \apart a'$ and $b \apart b'$
and $c \apart c'$ and $ca \apart c'a'$ and $\exists Q\ ca,c'a' \liesin Q$, and
any line $l$ and points $d_1,d_2\from l$ and point $d_3$ such that $ab
\meets_{d_1} a'b'$ and $bc \meets_{d_2} b'c'$ and $ca \meets_{d_3} l$.

\ind By theorem~3.12 $d_1 \apart d_2$ and $l = d_1d_2 \liesin P,P'$, so $P
\meets_l P'$.

\ind Choose a plane $Q$ such that $ca,c'a' \liesin Q$.

\ind Thus $c,a,c',a' \in Q$.

\ind Now $ca \apart l$, so $c;a \out l$,

\ind so since $P \meets_l P'$ this gives $c;a \out P'$,

\ind so $P' \apart Q$,

\ind but $c',a' \in P',Q$, so $c'a' \liesin P',Q$, so $P' \meets_{c'a'} Q$.

\ind Now $d_3 \in l \liesin P'$ and $d_3 \in ca \liesin Q$,

\ind so $d_3 \in c'a'$,

\ind so since $ca \apart c'a'$ this means $ca \meets_{d_3} c'a'$.

This shows that $\forall^\# P,P'\ \forall^\text{cl} a,b,c\from P\
\forall^\text{cl} a',b',c'\from P'\ (a \apart a' \and b \apart b' \and c \apart
c' \and ca \apart c'a' \and \exists Q\ ca,c'a' \liesin Q \imp \forall l\ \forall
d_1,d_2\from l\ \forall d_3\ (ab \meets_{d_1} a'b' \and bc \meets_{d_2} b'c'
\and ca \meets_{d_3} l \imp {ca \meets_{d_3} c'a'}))$.

\medbreak

(ii)

Consider any contralinear points $a,b,c$ and contralinear points $a',b',c'$ such
that $a \apart a'$ and $b \apart b'$ and $c \apart c'$ and $ca \apart c'a'$ and
${\exists o\ o \in aa',bb',cc'} \OR {aa' \parallel bb',cc'}$, and any line $l$
and points $d_1,d_2\from l$ and point $d_3$ such that $ab \meets_{d_1} a'b'$ and
$bc \meets_{d_2} b'c'$ and $ca \meets_{d_3} l$.

\ind Now $ab \apart a'b'$ and $bc \apart b'c'$,

\ind so by theorem~3.14 choose a plane $P'' \apart abc,a'b'c'$, contralinear
points $a'',b'',c'' \from P''$, and points $e,e' \out abc,a'b'c'$, such that
${a,a' \apart a''}$ and ${b,b' \apart b''}$ and $c,c' \apart c''$ and $ab,a'b'
\apart a''b''$ and $bc,b'c' \apart b''c''$ and $ca,c'a' \apart c''a''$ and $abe
\meets_{a''b''} a'b'e'$ and $bce \meets_{b''c''} b'c'e'$ and $cae
\meets_{c''a''} c'a'e'$.

\ind Since $ab \meets_{d_1} a'b'$ we have $d_1 \in ab \liesin abe$ and $d_1
\in a'b' \liesin a'b'e'$,

\ind so since $abe \meets_{a''b''} a'b'e'$ this gives $d_1 \in a''b''$.

\ind Thus $ab \meets_{d_1} a''b''$.

\ind Similarly $bc \meets_{d_2} b''c''$.

\ind We already know that $ca,c''a'' \liesin cae$, so $\exists Q\ ca,c''a''
\liesin Q$.

\ind Hence we can apply part~(i) to the points $a,b,c$ and $a'',b'',c''$,
giving $ca \meets_{d_3} c''a''$.

\ind Now, since $e' \out a'b'c'$ we have $c'a'e' \apart a'b'c'$,

\ind so since $c'a' \liesin c'a'e',a'b'c'$ this gives $c'a'e' \meets_{c'a'}
a'b'c'$.

\ind By theorem~3.12 $d_1 \apart d_2$ and $l = d_1d_2 \liesin a'b'c'$,

\ind so $d_3 \in c''a'' \liesin c'a'e'$ and $d_3 \in l \liesin a'b'c'$,

\ind so $d_3 \in c'a'$.

\ind Thus $ca \meets_{d_3} c'a'$.

This shows that $\forall^\text{cl} a,b,c\ \forall^\text{cl} a',b',c'\ (a \apart
a' \and b \apart b' \and c \apart c' \and ca \apart c'a' \and ({\exists o\ o \in
aa',bb',cc'} \OR aa' \parallel bb',cc') \imp \forall l\ \forall d_1,d_2\from l\
\forall d_3\ (ab \meets_{d_1} a'b' \and {bc \meets_{d_2} b'c'} \and ca
\meets_{d_3} l \imp ca \meets_{d_3} c'a'))$. \qed }

\bigbreak\f
The next theorem is the contrapositive of the previous one. It says that if
$d_1,d_2$ lie on a line $l$ and $d_3$ is a point at infinity then it also lies
on $l$.

\theorem 3.17.

\item{(i)} $\forall^\# P,P'\ \forall^\text{cl} a,b,c\from P\ \forall^\text{cl}
a',b',c'\from P'\ (a \apart a' \and b \apart b' \and c \apart c' \imp \newline
\forall l\ \forall d_1,d_2\from l\ (ab \meets_{d_1} a'b' \and bc \meets_{d_2}
b'c' \and ca \parallel c'a' \imp ca, c'a' \preparallel l))$

\item{(ii)} $\forall^\text{cl} a,b,c\ \forall^\text{cl}
a',b',c'\ (a \apart a' \and b \apart b' \and c \apart c' \and (\exists o\ o \in
aa',bb',cc' \OR aa' \parallel bb',cc') \imp \forall l\ \forall d_1,d_2\from l\
(ab \meets_{d_1} a'b' \and bc \meets_{d_2} b'c' \and ca \parallel c'a' \imp ca,
c'a' \preparallel l))$

\indentedlayout{

\proof

(i)

Consider any separate planes $P,P'$, any contralinear points $a,b,c\from P$ and
contralinear points $a',b',c'\from P'$ such that $a \apart a'$ and $b \apart b'$
and $c \apart c'$, and any line $l$ and points $d_1,d_2\from l$ such that $ab
\meets_{d_1} a'b'$ and $bc \meets_{d_2} b'c'$ and $ca \parallel c'a'$.

\ind Then $\exists Q\ ca,c'a' \liesin Q$.

\ind By theorem~3.12 $d_1 \apart d_2$ and $l = d_1d_2 \liesin P,P'$.

\ind Also $ca \liesin P$ and $c'a' \liesin P'$.

\ind Suppose $ca \meets l$.

\iind Choose the point $d_3$ such that $ca \meets_{d_3} l$.

\iind Then by theorem~3.16(i) $ca \meets_{d_3} c'a'$,

\iind but this contradicts $ca \parallel c'a'$.

\ind This shows that $\NOT\, ca \meets l$.

\ind Thus by theorem~3.4(vii) $ca \preparallel l$.

\ind Similarly $c'a' \preparallel l$.

This shows that $\forall^\# P,P'\ \forall^\text{cl} a,b,c\from P\
\forall^\text{cl} a',b',c'\from P'\ (a \apart a' \and b \apart b' \and c \apart
c' \imp \newline \forall l\ \forall d_1,d_2\from l\ (ab \meets_{d_1} a'b' \and
bc \meets_{d_2} b'c' \and ca \parallel c'a' \imp ca, c'a' \preparallel l))$.

\medbreak

(ii) is proved identically, except using theorem~3.16(ii) instead of
theorem~3.16(i). \qed }

\bigbreak\f
The next theorem essentially says that if one of the points, $d_1$ is an
ordinary point then so is one of others, $d_2$ or $d_3$: they cannot both be
points at infinity.

\theorem 3.18.

\item{(i)} $\forall^\# P,P'\ \forall^\text{cl} a,b,c\from P\ \forall^\text{cl}
a',b',c'\from P'\ (a \apart a' \and b \apart b' \and c \apart c' \and ab \meets
a'b' \and bc \apart b'c' \and ca \apart c'a' \and \exists Q\ bc,b'c' \liesin Q
\and \exists Q\ ca,c'a' \liesin Q \imp bc \meets b'c' \OR ca \meets c'a')$

\item{(ii)} $\forall^\text{cl} a,b,c\ \forall^\text{cl} a',b',c'\ (a \apart a'
\and b \apart b' \and c \apart c' \and ab \meets a'b' \and bc \apart b'c' \and
ca \apart c'a' \and (\exists o\ o \in aa',bb',cc' \OR aa' \parallel bb',cc')
\imp bc \meets b'c' \OR ca \meets c'a')$

\indentedlayout{

\proof

(i)

Consider any separate planes $P,P'$ and any contralinear points $a,b,c\from P$
and contralinear points $a',b',c'\from P'$ such that $a \apart a'$ and $b \apart
b'$ and $c \apart c'$ and $ab \meets a'b'$ and $bc \apart b'c'$ and $ca \apart
c'a'$ and $\exists Q\ bc,b'c' \liesin Q$ and $\exists Q\ ca,c'a' \liesin Q$.

\ind Choose a point $d_1$ such that $ab \meets_{d_1} a'b'$.

\ind Then $d_1 \in ab \liesin P$ and $d_1 \in a'b' \liesin P'$, so $P \meets
P'$.

\ind Choose the line $l$ such that $P \meets_l P'$.

\ind Now, $bc,ca,l \liesin P$, and $bc \meets_c ca$,

\ind so by axiom~3.2 $bc \meets l \OR l \meets ca$.

\ind Suppose $bc \meets l$.

\iind Choose the point $d_2$ such that $bc \meets_{d_2} l$.

\iind Choose a plane $Q$ such that $bc,b'c' \liesin Q$.

\iind Since $bc \meets l$ we have $bc \apart l$, so $b;c \out l$,

\iind so since $P \meets_l P'$ and $b,c \in P$ this means $b;c \out P'$,

\iind but $b,c \in Q$, so $P' \apart Q$,

\iind so $P' \meets_{b'c'} Q$.

\iind Now $d_2 \in l \liesin P'$ and $d_2 \in bc \liesin Q$,

\iind so $d_2 \in b'c'$.

\iind Since $bc \apart b'c'$ this gives $bc \meets_{d_2} b'c'$.

\ind This shows that $bc \meets l \imp bc \meets b'c'$.

\ind Similarly $l \meets ca \imp ca \meets c'a'$.

This shows that $\forall^\# P,P'\ \forall^\text{cl} a,b,c\from P\
\forall^\text{cl} a',b',c'\from P'\ (a \apart a' \and b \apart b' \and c \apart
c' \and ab \meets a'b' \and bc \apart b'c' \and ca \apart c'a' \and \exists Q\
bc,b'c' \liesin Q \and \exists Q\ ca,c'a' \liesin Q \imp bc \meets b'c' \OR ca
\meets c'a')$.

\medbreak

(ii)

Consider any contralinear points $a,b,c$ and contralinear points $a',b',c'$ such
that $a \apart a'$ and $b \apart b'$ and $c \apart c'$ and $ab \meets a'b'$ and
$bc \apart b'c'$ and $ca \apart c'a'$ and $\exists o\ o \in aa',bb',cc' \OR aa'
\parallel bb',cc'$.

\ind Define the planes $P \equiv abc$ and $P' \equiv a'b'c'$.

\ind By theorem~3.13 $\apart\!(aa',bb',cc')$ and $\exists Q\ bc,b'c' \liesin Q$
and $\exists Q\ ca,c'a' \liesin Q$.

\ind By theorem~3.14 choose a plane $P'' \apart P,P'$ and contralinear points
$a'',b'',c'' \from P''$ and points $e,e' \out P,P'$ such that $a,a' \apart a''$
and $b,b' \apart b''$ and $c,c' \apart c''$ and $ab,a'b' \apart a''b''$ and
$bc,b'c' \apart b''c''$ and $ca,c'a' \apart c''a''$ and $abe \meets_{a''b''}
a'b'e'$ and $bce \meets_{b''c''} b'c'e'$ and $cae \meets_{c''a''} c'a'e'$.

\ind Choose the point $d_1$ such that $ab \meets_{d_1} a'b'$.

\ind Then $d_1 \in ab \liesin abe$ and $d_1 \in a'b' \liesin a'b'e'$,

\ind so since $abe \meets_{a''b''} a'b'e'$ this gives $d_1 \in a''b''$.

\ind Thus $ab \meets_{d_1} a''b''$.

\ind Note also that $bc,b''c'' \liesin bce$, so $\exists Q\ bc,b''c'' \liesin
Q$.

\ind Similarly $ca,c''a'' \liesin cae$, so $\exists Q\ ca,c''a'' \liesin Q$.

\ind Hence applying part~(i) to the points $a,b,c$ and $a'',b'',c''$ gives $bc
\meets b''c'' \OR ca \meets c''a''$.

\ind Suppose $bc \meets b''c''$.

\iind Choose the point $d_2$ such that $bc \meets_{d_2} b''c''$.

\iind Then $d_2 \in b''c'' \liesin b'c'e'$ and $d_2 \in bc \liesin P$.

\iind Then since $bc \apart b'c'$ and $\exists Q\ bc,b'c' \liesin Q$
theorem~2.28(iv) gives $d_2 \out b'c' \OR bc \meets b'c'$.

\iind Suppose $d_2 \out b'c'$.

\iiind Since $e' \out P'$ we have $b'c'e' \apart P'$,

\iiind so $b'c'e' \meets_{b'c'} P'$,

\iiind so since $d_2 \in b'c'e'$ this gives $d_2 \out P'$,

\iiind but $d_2 \in P$, so $P \apart P'$,

\iiind So by part~(i) $bc \meets b'c' \OR ca \meets c'a'$.

\iind This shows that $d_2 \out b'c' \imp bc \meets b'c' \OR ca \meets c'a'$.

\iind Thus in either case $bc \meets b'c' \OR ca \meets c'a'$.

\ind This shows that $bc \meets b''c'' \imp bc \meets b'c' \OR ca \meets c'a'$.

\ind Similarly $ca \meets c''a'' \imp bc \meets b'c' \OR ca \meets c'a'$.

\ind Thus in both cases $bc \meets b'c' \OR ca \meets c'a'$.

This shows that $\forall^\text{cl} a,b,c\ \forall^\text{cl} a',b',c'\ (a \apart
a' \and b \apart b' \and c \apart c' \and ab \meets a'b' \and bc \apart b'c'
\and ca \apart c'a' \and (\exists o\ o \in aa',bb',cc' \OR aa' \parallel
bb',cc') \imp bc \meets b'c' \OR ca \meets c'a')$. \qed }

\bigbreak\f
The next theorem is a simple corollary of the previous one. It says that if
$d_1$ is an ordinary point and $d_2$ is a point at infinity then $d_3$ must be
an ordinary point.

\theorem 3.19.

\item{(i)} $\forall^\text{cl} a,b,c\ \forall^\text{cl}
a',b',c'\ (a \apart a' \and b \apart b' \and c \apart c' \and ab \meets a'b'
\and bc \parallel b'c' \and ca \apart c'a' \and (\exists o\ o \in aa',bb',cc'
\OR aa' \parallel bb',cc') \imp ca \meets c'a')$

\item{(ii)} $\forall^\text{cl} a,b,c\ \forall^\text{cl} a',b',c'\ (a \apart a'
\and b \apart b' \and c \apart c' \and ab \parallel a'b' \and bc \parallel b'c'
\and ca \apart c'a' \and (\exists o\ o \in aa',bb',cc' \OR aa' \parallel
bb',cc') \imp ca \parallel c'a')$

\indentedlayout{

\proof

(i)

Consider any contralinear points $a,b,c$ and $a',b',c'$ such that $a \apart a'$
and $b \apart b'$ and $c \apart c'$ and $ab \meets a'b'$ and $bc \parallel b'c'$
and $ca \apart c'a'$ and $\exists o\ o \in aa',bb',cc' \OR aa' \parallel
bb',cc'$.

\ind By theorem~3.18(ii) $bc \meets b'c' \OR ca \meets c'a'$,

\ind but theorem~2.33(ii) rules out $bc \meets b'c'$,

\ind so in fact $ca \meets c'a'$.

This shows that $\forall^\text{cl} a,b,c\ \forall^\text{cl} a',b',c'\ (a \apart
a' \and b \apart b' \and c \apart c' \and ab \meets a'b' \and bc \parallel b'c'
\and ca \apart c'a' \and (\exists o\ o \in aa',bb',cc' \OR aa' \parallel
bb',cc') \imp ca \meets c'a')$.

\medbreak

(ii)

Consider any contralinear points $a,b,c$ and $a',b',c'$ such that $a \apart a'$
and $b \apart b'$ and $c \apart c'$ and $ab \parallel a'b'$ and $bc \parallel
b'c'$ and $ca \apart c'a'$ and $\exists o\ o \in aa',bb',cc' \OR aa' \parallel
bb',cc'$.

\ind By theorem~3.13 choose a plane $Q$ such that $ca,c'a' \liesin Q$.

\ind Suppose $ca \meets c'a'$.

\iind Applying part~(i), swapping $b,b' \leftrightarrow c,c'$, gives $ab
\meets a'b'$,

\iind which by theorem~2.33(ii) contradicts the hypothesis $ab \parallel a'b'$.

\ind This shows that $\NOT\, ca \meets c'a'$.

\ind Hence by theorem~2.33(iii) $ca \parallel c'a'$.

This shows that $\forall^\text{cl} a,b,c\ \forall^\text{cl} a',b',c'\ (a \apart
a' \and b \apart b' \and c \apart c' \and ab \parallel a'b' \and bc \parallel
b'c' \and ca \apart c'a' \and (\exists o\ o \in aa',bb',cc' \OR aa' \parallel
bb',cc') \imp ca \parallel c'a')$. \qed }

\bigbreak\f
Now we turn to the converse. If the points $d_1,d_2,d_3$ are collinear (and are
all ordinary points), then, if $aa',bb'$ go through a point $o$, so does $cc'$.
Part~(i) covers the case where $o$ is ordinary and part~(ii) covers the case
where $o$ is at infinity. I have had to assume the two triangles $\triangle
abc,\triangle{a'}{b'}{c'}$ lie on the same plane.

\theorem 3.20.

\item{(i)} $\forall P\ \forall^\text{cl} a,b,c\from P\ \forall^\text{cl}
a',b',c'\from P\ (a \apart a' \and b \apart b' \and c \apart c' \imp \newline
\forall l\ \forall d_1,d_2,d_3\from l\ \forall o\ ({o \in aa',bb'} \and ab
\meets_{d_1} a'b' \and bc \meets_{d_2} b'c' \and ca \meets_{d_3} c'a' \imp o \in
cc'))$

\item{(ii)} $\forall P\ \forall^\text{cl} a,b,c\from P\ \forall^\text{cl}
a',b',c'\from P\ (a \apart a' \and b \apart b' \and c \apart c' \imp \newline
\forall l\ \forall d_1,d_2,d_3\from l\ ({aa' \parallel bb'} \and ab \meets_{d_1}
a'b' \and bc \meets_{d_2} b'c' \and ca \meets_{d_3} c'a' \imp aa',bb' \parallel
cc'))$

\indentedlayout{

\proof

(i)

Consider any plane $P$, any contralinear points $a,b,c\from P$ and contralinear
points $a',b',c'\from P$ such that $a \apart a'$ and $b \apart b'$ and $c \apart
c'$, and any line $l$, points $d_1,d_2,d_3\from l$ and point $o$ such that ${o
\in aa',bb'}$ and $ab \meets_{d_1} a'b'$ and $bc \meets_{d_2} b'c'$ and $ca
\meets_{d_3} c'a'$.

Then $ab,bc,ca,a'b',b'c',c'a',aa',bb',cc' \liesin P$, so $d_1,d_2,d_3,o \in P$.

\ind By theorem~3.12 $\apart\!(d_1,d_2,d_3)$ and $l = d_1d_2 \liesin P$.

\ind Note that $ab \apart a'b'$, so by theorem~1.6 $aa' \apart bb'$, so
$aa' \meets_o bb'$.

\ind Also
$$\eqqalignno\quad{
l \apart ca
&\iff d_1 \out ca
&\text{since $l=d_3d_1$ and $d_3 \in ca$} \cr
&\iff d_1 \apart a &\text{since $ca \meets_a ab$ and $d_1 \in ab$} \cr
&\iff a \out a'b' &\text{since $ab \meets_{d_1} a'b'$ and $a \in ab$} \cr
&\iff b' \out aa'. &\cr
}&(1)$$

\ind Similarly $l \apart ca \iff d_2 \out ca \iff d_2 \apart c \iff c \out b'c'
\iff b' \out cc'$, (2)

\ind and $l \apart a'b' \iff d_2 \out a'b' \iff d_2 \apart b' \iff b' \out bc
\iff c \out bb'$, (3)

\ind and $l \apart a'b' \iff d_3 \out a'b' \iff d_3 \apart a' \iff a' \out ca
\iff c \out aa'$. (4)

\ind Since $c \apart c'$ we have $c \apart o \OR o \apart c'$.

\ind Suppose $c \apart o$.

\iind Since $b'c' \meets_{c'} c'a'$ axiom~3.2 gives $b'c' \meets oc \OR oc
\meets c'a'$.

\iind Suppose $b'c' \meets oc$.

\iiind Then $b'c' \apart oc$,

\iiind so $b';c' \out oc$,

\iiind so $b' \apart o \OR o \out cc'$, respectively.

\iiind Suppose $o \out cc'$.

\iiiind Then $o \apart b' \OR b' \out cc'$.

\iiiind Using (2), (1) and $aa' \meets_o bb'$ gives
$b' \out cc' \iff l \apart ca \iff b' \out aa' \iff b' \apart o$.

\iiiind Thus in both cases $b' \apart o$.

\iiind This shows that $o \out cc' \imp b' \apart o$.

\iiind Thus in both cases $b' \apart o$,

\iiind so, by $aa' \meets_o bb'$ again, $b' \out aa'$,

\iiind so, by (1) again, $l \apart ca$,

\iiind so $ca \meets_{d_3} l$.

\iiind Choose the point $c^*$ such that $b'c' \meets_{c^*} oc$.

\iiind Then $c^* \in oc \liesin P$.

\iiind By (2), $c \out b'c'$,

\iiind so $c \apart c^*$.

\iiind Since $c \apart o$ and $aa' \meets_o bb'$ we have $c \out aa';bb'$.

\iiind On the other hand, by (4) and (3), $c \out aa' \iff l \apart a'b' \iff c
\out bb'$.

\iiind So in fact $c \out aa'$ and $c \out bb' = ob'$,

\iiind so $b' \out oc$,

\iiind so $b' \apart c^*$,

\iiind so since $a'b' \meets_{b'} b'c'$ and $c^* \in b'c'$ this means $c^*
\out a'b'$,

\iiind i.e., the points $a',b',c^*$ are contralinear.

\iiind By (4), $a' \out ca$, so $ca \apart c^*a'$.

\iiind Since $o \in aa',bb',cc^*$ and $ab \meets_{d_1} a'b'$ and $bc
\meets_{d_2} b'c' = b'c^*$, applying theorem~3.16(ii) to $a,b,c$ and
$a',b',c^*$ gives $ca \meets_{d_3} c^*a'$.

\iiind By (4), $d_3 \apart a'$,

\iiind with $d_3,a' \in c'a',c^*a'$, so $c'a' = c^*a'$,

\iiind so $c^* \in c'a'$,

\iiind but $c^* \in b'c'$ and $b'c' \meets_{c'} c'a'$, so $c^* = c'$,

\iiind so $c' \in oc$,

\iiind so $o \in cc'$.

\iind This shows that $b'c' \meets oc \imp o \in cc'$.

\iind Similarly $oc \meets c'a' \imp o \in cc'$.

\iind Thus in both cases $o \in cc'$.

\ind This shows that $c \apart o \imp o \in cc'$.

\ind Similarly $o \apart c' \imp o \in cc'$.

\ind Thus in both cases $o \in cc'$.

This shows that $\forall P\ \forall^\text{cl} a,b,c\from P\ \forall^\text{cl}
a',b',c'\from P\ (a \apart a' \and b \apart b' \and c \apart c' \imp \newline
\forall l\ \forall d_1,d_2,d_3\from l\ \forall o\ ({o \in aa',bb'} \and ab
\meets_{d_1} a'b' \and bc \meets_{d_2} b'c' \and ca \meets_{d_3} c'a' \imp o \in
cc'))$.

\medbreak

(ii)

Consider any plane $P$, any contralinear points $a,b,c\from P$, and contralinear
points $a',b',c'\from P$ such that $a \apart a'$ and $b \apart b'$ and $c \apart
c'$, and any line $l$ and points $d_1,d_2,d_3\from l$ such that ${aa' \parallel
bb'}$ and $ab \meets_{d_1} a'b'$ and $bc \meets_{d_2} b'c'$ and $ca \meets_{d_3}
c'a'$.

\ind Then $aa',bb',cc' \liesin P$.

\ind Now $ca \apart c'a'$ and $bc \apart b'c'$, so by theorem~1.6
$aa' \apart cc'$ and $bb' \apart cc'$.

\ind Suppose $aa' \meets cc'$.

\iind Choose the point $o$ such that $aa' \meets_o cc'$.

\iind By part~(i) $o \in bb'$.

\iind Thus $o \in aa',bb'$, contradicting $aa' \parallel bb'$.

\ind Thus rules out $aa' \meets cc'$.

\ind Hence by theorem~2.33(iii) $aa' \parallel cc'$.

\ind Hence by theorem~3.2(i) $bb' \parallel cc'$.

This shows that $\forall P\ \forall^\text{cl} a,b,c\from P\ \forall^\text{cl}
a',b',c'\from P\ (a \apart a' \and b \apart b' \and c \apart c' \imp \newline
\forall l\ \forall d_1,d_2,d_3\from l\ ({aa' \parallel bb'} \and ab \meets_{d_1}
a'b' \and bc \meets_{d_2} b'c' \and ca \meets_{d_3} c'a' \imp aa',bb' \parallel
cc'))$. \qed }

\bigbreak\f
The next theorem is similar, but treats the case where $d_1,d_2,d_3$ are all
points at infinity, i.e., they lie on the line at infinity.

\theorem 3.21.

\item{(i)} $\forall P\ \forall^\text{cl} a,b,c \from P\ \forall^\text{cl}
a',b',c' \from P\ \forall o\ (a \apart a' \and b \apart b' \and c \apart c' \and
ab \parallel a'b' \and bc \parallel b'c' \and ca \parallel c'a' \and o \in
aa',bb' \imp o \in cc')$

\item{(ii)} $\forall P\ \forall^\text{cl} a,b,c \from P\ \forall^\text{cl}
a',b',c' \from P\ (a \apart a' \and b \apart b' \and c \apart c' \and ab
\parallel a'b' \and bc \parallel b'c' \and ca \parallel c'a' \and {aa' \parallel
bb'} \imp aa',bb' \parallel cc')$

\indentedlayout{

\proof

(i)

Consider any plane $P$, any contralinear points $a,b,c \from P$, any
contralinear points $a',b',c' \from P$, and any point $o$, such that $a \apart
a'$ and $b \apart b'$ and $c \apart c'$ and $ab \parallel a'b'$ and $bc
\parallel b'c'$ and $ca \parallel c'a'$ and $o \in aa',bb'$.

\ind Then $aa' \liesin P$, so $o \in P$.

\ind Since $ab \parallel a'b'$ we have $a,b \out a'b'$ and $a',b' \out ab$.

\ind Since $bc \parallel b'c'$ we have $b,c \out b'c'$ and $b',c' \out bc$.

\ind Since $ca \parallel c'a'$ we have $a,c \out c'a'$ and $a',c' \out ca$.

\ind Hence $a,a' \out bb'$, so $a,a' \apart o$.

\ind Similarly $b,b' \out aa'$, so $b,b' \apart o$.

\ind Similarly $c,c' \out aa'$, so $c,c' \apart o$.

\ind Since $c \out aa' = oa$, we have $o \out ca$, so
$oc \apart ca$, so $oc \meets_c ca$,

\ind so since $ca \parallel c'a'$ theorem~3.2(v) gives $oc \meets
c'a'$.

\ind Choose the point $c^*$ such that $oc \meets_{c^*} c'a'$.

\ind Then $c^* \in oc \liesin P$.

\ind Since $c \out c'a'$ and $c^* \in c'a'$ we have $c \apart c^*$.

\ind Since $c \out aa' = oa'$ we have $a' \out oc$, but $c^* \in oc$, so
$a' \apart c^*$,

\ind so $b' \out c'a' = a'c^*$, i.e, $a',b',c^*$ are contralinear.

\ind Since $b' \out bc$ we have $bc \apart b'c^*$,

\ind so, since $o \in aa',bb',cc^*$ and $ab \parallel a'b'$ and $ca \parallel
c'a' = c^*a'$, applying theorem~3.19(ii) to the points $b,a,c$ and $b',a',c^*$
gives $bc \parallel b'c^*$,

\ind so since $bc \parallel b'c'$ theorem~3.3(i) gives $b'c^* = b'c'$,

\ind so $c^* \in b'c'$.

\ind Since $a',b',c'$ are contralinear, $c'a' \meets_{c'} b'c'$,

\ind so $c^* = c'$,

\ind so $o \in cc^* = cc'$.

This shows that $\forall P\ \forall^\text{cl} a,b,c \from P\ \forall^\text{cl}
a',b',c' \from P\ \forall o\ (a \apart a' \and b \apart b' \and c \apart c' \and
ab \parallel a'b' \and bc \parallel b'c' \and ca \parallel c'a' \and o \in
aa',bb' \imp o \in cc')$.

\medbreak

(ii)

Consider any plane $P$, any contralinear points $a,b,c \from P$, and any
contralinear points $a',b',c' \from P$, such that $a \apart a'$ and $b \apart
b'$ and $c \apart c'$ and $ab \parallel a'b'$ and $bc \parallel b'c'$ and $ca
\parallel c'a'$ and $aa' \parallel bb'$.

\ind Then $aa',cc' \liesin P$.

\ind Since $ca \parallel c'a'$ we have $c \out c'a'$,

\ind so $a' \out cc'$,

\ind so $aa' \apart cc'$.

\ind Suppose $aa' \meets cc'$.

\iind Choose the point $o$ such that $aa' \meets_o cc'$.

\iind By part~(i) $o \in bb'$.

\iind However, $o \in aa',bb'$ contradicts $aa' \parallel bb'$.

\ind This shows that $\NOT\, aa' \meets cc'$.

\ind Hence by theorem~2.33(iii) $aa' \parallel cc'$.

\ind Similarly (swapping $a,a' \leftrightarrow b,b'$) $bb' \parallel cc'$.

This shows that $\forall P\ \forall^\text{cl} a,b,c \from P\ \forall^\text{cl}
a',b',c' \from P\ (a \apart a' \and b \apart b' \and c \apart c' \and ab
\parallel a'b' \and bc \parallel b'c' \and ca \parallel c'a' \and {aa' \parallel
bb'} \imp aa',bb' \parallel cc')$. \qed }

\bigbreak\f
Finally we treat the case where two points, $d_1,d_2$, are ordinary points on
$l$ and $d_3$ is the point at infinity on $l$. Parts~(i,ii): if two of the three
lines $aa',bb',cc'$ go through $o$ then so does the third. Parts~(iii,iv): if
two of the lines meet at infinity then so does the third.

\theorem 3.22.

\item{(i)} $\forall P\ \forall^\text{cl} a,b,c\from P\ \forall^\text{cl}
a',b',c'\from P\ \forall l\ \forall d_1,d_2\from l\ \forall o\ (a \apart a' \and
b \apart b' \and c \apart c' \and ab \meets_{d_1} a'b' \and bc \meets_{d_2} b'c'
\and ca \parallel c'a' \and ca,c'a' \preparallel l \and o \in aa',bb' \imp o \in
cc')$

\item{(ii)} $\forall P\ \forall^\text{cl} a,b,c\from P\ \forall^\text{cl}
a',b',c'\from P\ \forall l\ \forall d_1,d_2\from l\ \forall o\ (a \apart a' \and
b \apart b' \and c \apart c' \and ab \meets_{d_1} a'b' \and bc \meets_{d_2} b'c'
\and ca \parallel c'a' \and ca,c'a' \preparallel l \and o \in aa',cc' \imp o \in
bb')$

\item{(iii)} $\forall P\ \forall^\text{cl} a,b,c\from P\ \forall^\text{cl}
a',b',c'\from P\ \forall l\ \forall d_1,d_2\from l\ \forall o\ (a \apart a' \and
b \apart b' \and c \apart c' \and ab \meets_{d_1} a'b' \and bc \meets_{d_2} b'c'
\and ca \parallel c'a' \and ca,c'a' \preparallel l \and aa' \parallel bb' \imp
aa',bb' \parallel cc')$

\item{(iv)} $\forall P\ \forall^\text{cl} a,b,c\from P\ \forall^\text{cl}
a',b',c'\from P\ \forall l\ \forall d_1,d_2\from l\ \forall o\ (a \apart a' \and
b \apart b' \and c \apart c' \and ab \meets_{d_1} a'b' \and bc \meets_{d_2} b'c'
\and ca \parallel c'a' \and ca,c'a' \preparallel l \and aa' \parallel cc' \imp
aa',cc' \parallel bb')$

\indentedlayout{

\proof

(i)

Consider any plane $P$, any contralinear points $a,b,c\from P$ and contralinear
points $a',b',c'\from P$, any line $l$, and any points $d_1,d_2\from l$ and $o$,
such that $a \apart a'$ and $b \apart b'$ and $c \apart c'$ and $ab \meets_{d_1}
a'b'$ and $bc \meets_{d_2} b'c'$ and $ca \parallel c'a'$ and $ca,c'a'
\preparallel l$ and $o \in aa',bb'$.

\ind Then $ab,bc,ca,a'b',b'c',c'a',aa',bb',cc' \liesin P$,

\ind so $d_1,d_2,o \in P$.

\ind By theorem~3.12 $d_1 \apart d_2$ and $l = d_1d_2 \liesin P$.

\ind Since $a'b' \meets_{a'} c'a'$ theorem~2.33(v) gives $a'b' \apart l \OR l
\meets c'a'$,

\ind but $l \meets c'a'$ is impossible by theorem~3.4(vi), so in fact $a'b'
\apart l$,

\ind so, since $l = d_1d_2$ and $d_1 \in a'b'$, this gives $d_2 \out a'b'$,

\ind so $d_2 \apart b'$,

\ind so since $bc \meets_{d_2} b'c'$ this gives $b' \out bc$, so $c \out bb'$.

\ind Since $ca \meets_c bc$ theorem~2.33(v) gives $ca \meets l \OR l \apart bc$,

\ind but $ca \meets l$ is impossible by theorem~3.4(vi), so in fact $l \apart
bc$,

\ind so since $l = d_1d_2$ and $d_2 \in bc$ this gives $d_1 \out bc$,

\ind so $d_1 \apart b$,

\ind so since $ab \meets_{d_1} a'b'$ this gives $b \out a'b'$,

\ind so $a' \out bb'$,

\ind so $a' \apart o$.

\ind Since $ca \parallel c'a'$ we have $a' \out ca$, so $c \out aa' = oa'$, so
$c \apart o$ and $a' \out oc$.

\ind Now, $ca \apart c'a'$, so $ca \apart l \OR l \apart c'a'$.

\ind Suppose $ca \apart l$.

\iind Then by theorem~3.4(iv) $ca \parallel l$.

\iind so since $d_1 \in l$ this gives $a \apart d_1$,

\iind so since $ab \meets_{d_1} a'b'$ this gives $a \out a'b'$,

\iind so $b' \out aa'$, so $b' \apart o$,

\iind so $c \out bb' = ob'$,

\iind so $b' \out oc$.

\iind Since $b'c' \meets_{c'} c'a'$ axiom~3.2 gives $b'c' \meets oc \OR oc
\meets c'a'$.

\iind Suppose $b'c' \meets oc$.

\iiind Choose the point $c^*$ such that $b'c' \meets_{c^*} oc$.

\iiind Then $c^* \in P$.
\iiind Since $ca \parallel l$ and $d_2 \in l$ we have $d_2 \apart c$,

\iiind so since $bc \meets_{d_2} b'c'$ this gives $c \out b'c'$,

\iiind so since $c^* \in b'c'$ this gives $c \apart c^*$,

\iiind so $o \in oc = cc^*$.

\iiind Since $b' \out oc$ we have $b' \apart c^*$,

\iiind so $bc \meets_{d_2} b'c' = b'c^*$,

\iiind and since $a'b' \meets_{b'} b'c'$ and $c^* \in b'c'$ this gives $c^*
\out a'b'$,

\iiind i.e., the points $a',b',c^*$ are contralinear.

\iiind Since $ca \parallel c'a'$ we have $a' \out ca$, so $ca \apart c^*a'$.

\iiind Suppose $ca \meets c^*a'$.

\iiiind Choose the point $d^*_3$ such that $ca \meets_{d^*_3} c^*a'$.

\iiiind Applying theorem~3.15(ii) to the points $a,b,c$ and $a',b',c^*$
gives $\exists l\ d_1,d_2,d^*_3 \in l$,

\iiiind and hence $d^*_3 \in d_1d_2 = l$.

\iiiind Thus $d^*_3 \in ca,l$,

\iiiind contradicting $ca \parallel l$.

\iiind This rules out $ca \meets c^*a'$.

\iiind Hence by theorem~2.33(iii) $ca \parallel c^*a'$.

\iiind But $ca \parallel c'a'$, so by theorem~3.3(i) $c^*a' = c'a'$,

\iiind so $c^* \in c'a'$,

\iiind but also $c^* \in b'c'$ and $b'c' \meets_{c'} c'a'$, so $c^* = c'$,

\iiind so $o \in cc^* = cc'$.

\iind This shows that $b'c' \meets oc \imp o \in cc'$.

\iind Suppose $oc \meets c'a'$.

\iiind Choose the point $c^*$ such that $oc \meets_{c^*} c'a'$.

\iiind Then $c^* \in P$.

\iiind Since $ca \parallel c'a'$ we have $c \out c'a'$,

\iiind so $c \apart c^*$,

\iiind so $o \in oc = cc^*$.

\iiind Since $a' \out oc$ we have $a' \apart c^*$,

\iiind so $ca \parallel c'a' = c^*a'$.

\iiind Since $c'a' \meets_{a'} a'b'$ and $c^* \in c'a'$ we have $c^* \out
a'b'$,

\iiind i.e., the points $a',b',c^*$ are contralinear.

\iiind Since $b' \out bc$ we have $bc \apart b'c^*$.

\iiind Applying theorem~3.19(i) to the points $b,a,c$ and $b',a',c^*$ gives
$bc \meets b'c^*$.

\iiind Choose the point $d^*_2$ such that $bc \meets_{d^*_2} b'c^*$.

\iiind Then by theorem~3.12 $d_1 \apart d^*_2$.

\iiind Since $a \apart d_1$ and $ca \meets_a ab$ we have $d_1 \out ca$,

\iiind so $ca \apart d_1d^*_2$.

\iiind Applying theorem~3.17(ii) to the points $a,b,c$ and $a',b',c^*$ gives
$ca \parallel d_1d^*_2$.

\iiind But $ca \parallel l = d_1d_2$, so by theorem~3.3(i) $d_1d^*_2 =
l$,

\iiind so $d^*_2 \in l$.

\iiind Since $d_2,d^*_2 \in l,bc$ and $l \apart bc$ we have $d_2=d^*_2$,

\iiind so $d_2 \in b'c^*$.

\iiind Since $d_2,b' \in b'c',b'c^*$ and $d_2 \apart b'$ this gives $b'c' =
b'c^*$,

\iiind so $c^* \in b'c'$.

\iiind Since $c^* \in b'c',c'a'$ and $b'c' \meets_{c'} c'a'$ this gives $c^* =
c'$,

\iiind so $o \in cc^* = cc'$.

\iind This shows that $oc \meets c'a' \imp o \in cc'$.

\iind Thus in both cases $o \in cc'$.

\ind This shows that $ca \apart l \imp o \in cc'$.

\ind Similarly $l \apart c'a' \imp o \in cc'$.

\ind Thus in both cases $o \in cc'$.

This shows that $\forall P\ \forall^\text{cl} a,b,c\from P\ \forall^\text{cl}
a',b',c'\from P\ \forall l\ \forall d_1,d_2\from l\ \forall o\ (a \apart a' \and
b \apart b' \and c \apart c' \and ab \meets_{d_1} a'b' \and bc \meets_{d_2} b'c'
\and ca \parallel c'a' \and ca,c'a' \preparallel l \and o \in aa',bb' \imp o \in
cc')$.

\medbreak

(ii)

Consider any plane $P$, any contralinear points $a,b,c\from P$ and contralinear
points $a',b',c'\from P$, any line $l$, and any points $d_1,d_2\from l$ and $o$,
such that $a \apart a'$ and $b \apart b'$ and $c \apart c'$ and $ab \meets_{d_1}
a'b'$ and $bc \meets_{d_2} b'c'$ and $ca \parallel c'a'$ and $ca,c'a'
\preparallel l$ and $o \in aa',cc'$.

\ind Then $ab,bc,ca,a'b',b'c',c'a',aa',bb',cc' \liesin P$,

\ind so $d_1,d_2,o \in P$.

\ind By theorem~3.12 $d_1 \apart d_2$ and $l = d_1d_2 \liesin P$.

\ind Now $ca \meets_c bc$,

\ind so by theorem~2.33(v) $ca \meets l \OR l \apart bc$,

\ind but $ca \meets l$ is impossible since $ca \preparallel l$, so in fact $l
\apart bc$,

\ind so, since $l=d_1d_2$ and $d_2 \in bc$, this means $d_1 \out bc$,

\ind so $d_1 \apart b$,

\ind so, since $ab \meets_{d_1} a'b'$, this gives $b \out a'b'$.

\ind Since $ca \parallel c'a'$ we have $c,a \out c'a'$ and $c',a' \out ca$,

\ind so $a',a \out cc'$ and $c',c \out aa'$,

\ind so $a',a,c',c \apart o$.

\ind We have $ca \apart c'a'$, so $ca \apart l \OR l \apart c'a'$.

\ind Suppose $l \apart c'a'$.

\iind Then by theorem~3.4(iv) $c'a' \parallel l$,

\iind so $a' \apart d_1$ and $c' \apart d_2$,

\iind so, since $ab \meets_{d_1} a'b'$ and $bc \meets_{d_2} b'c'$, this gives
$a' \out ab$ and $c' \out bc$,

\iind so $b \out aa',cc'$,

\iind so $b \apart o$.

\iind Since $a'b' \meets_{b'} b'c'$ axiom~3.2 gives $a'b' \meets ob \OR ob
\meets b'c'$.

\iind Suppose $a'b' \meets ob$.

\iiind Choose a point $b^*$ such that $a'b' \meets_{b^*} ob$.

\iiind Then $b^* \in a'b' \liesin P$.

\iiind Since $b \out a'b'$ we have $b \apart b^*$, so $o \in ob=bb^*$.

\iiind Also $b \out aa' = oa'$,

\iiind so $a' \out ob$,

\iiind so $a' \apart b^*$,

\iiind so since $c'a' \meets_{a'} a'b'$ this gives $b^* \out c'a'$,

\iiind i.e., the points $a',b^*,c'$ are contralinear.

\iiind Since $c' \out bc$ we have $bc \apart b^*c'$.

\iiind Since $ab \meets_{d_1} a'b' = a'b^*$, applying theorem~3.19(i) to the
points $b,a,c$ and $b^*,a',c'$ gives $bc \meets b^*c'$.

\iiind Choose the point $d^*_2$ such that $bc \meets_{d^*_2} b^*c'$.

\iiind Then $d^*_2 \in bc \liesin P$.

\iiind By theorem~3.12 $d_1 \apart d^*_2$.

\iiind Define the line $l^* \equiv d_1d^*_2 \liesin P$.

\iiind Suppose $l \apart l^*$.

\iiiind Then $l \meets_{d_1} l^*$,

\iiiind so by axiom~3.2 $l \meets ca \OR ca \meets l^*$.

\iiiind But $l \meets ca$ is impossible since $ca \preparallel l$, so in fact
$ca \meets l^*$,

\iiiind so applying theorem~3.16(ii) to the points $a,b,c$ and $a',b^*,c'$ and
the points $d_1,d_2^* \from l^*$ gives $ca \meets c'a'$,

\iiiind contrary to hypothesis.

\iiind This shows that $l = l^*$.

\iiind Thus $d_2,d^*_2 \in l,bc$, where we know $l \apart bc$,

\iiind so $d_2 = d^*_2$.

\iiind Thus $c',d_2 \in b'c',b^*c'$, where we know $c' \apart d_2$,

\iiind so $b'c' = b^*c'$,

\iiind so $b^* \in b'c'$,

\iiind so since $a'b' \meets_{b'} b'c'$ and $b^* \in a'b'$ this gives $b^* =
b'$,

\iiind so $o \in bb^* = bb'$.

\iind This shows that $a'b' \meets ob \imp o \in bb'$.

\iind Similarly $ob \meets b'c' \imp o \in bb'$.

\iind Thus in both cases $o \in bb'$.

\ind This shows that $l \apart c'a' \imp o \in bb'$.

\ind Similarly $ca \apart l \imp o \in bb'$.

\ind Thus in both cases $o \in bb'$.

This shows that $\forall P\ \forall^\text{cl} a,b,c\from P\ \forall^\text{cl}
a',b',c'\from P\ \forall l\ \forall d_1,d_2\from l\ \forall o\ (a \apart a' \and
b \apart b' \and c \apart c' \and ab \meets_{d_1} a'b' \and bc \meets_{d_2} b'c'
\and ca \parallel c'a' \and ca,c'a' \preparallel l \and o \in aa',cc' \imp o \in
bb')$.

\medbreak

(iii)

Consider any plane $P$, any contralinear points $a,b,c\from P$ and contralinear
points $a',b',c'\from P$, any line $l$, and any points $d_1,d_2\from l$, such
that $a \apart a'$ and $b \apart b'$ and $c \apart c'$ and $ab \meets_{d_1}
a'b'$ and $bc \meets_{d_2} b'c'$ and $ca \parallel c'a'$ and $ca,c'a'
\preparallel l$ and $aa' \parallel bb'$.

\ind Then $aa',cc' \liesin P$.

\ind Now $bc \apart b'c'$ and $ca \apart c'a'$, so by theorem~1.6 $bb' \apart
cc'$ and $aa' \apart cc'$.

\ind Suppose $aa' \meets cc'$.

\iind Choose the point $o$ such that $aa' \meets_o cc'$.

\iind By part~(ii) $o \in bb'$.

\iind But $o \in aa',bb'$ contradicts $aa' \parallel bb'$.

\ind This rules out $aa' \meets cc'$.

\ind Hence by theorem~2.33(iii) $aa' \parallel cc'$.

\ind Hence by theorem~3.2(i) $bb' \parallel cc'$.

This shows that $\forall P\ \forall^\text{cl} a,b,c\from P\ \forall^\text{cl}
a',b',c'\from P\ \forall l\ \forall d_1,d_2\from l\ \forall o\ (a \apart a' \and
b \apart b' \and c \apart c' \and ab \meets_{d_1} a'b' \and bc \meets_{d_2} b'c'
\and ca \parallel c'a' \and ca,c'a' \preparallel l \and aa' \parallel bb' \imp
aa',bb' \parallel cc')$.

\medbreak

(iv)

Consider any plane $P$, any contralinear points $a,b,c\from P$ and contralinear
points $a',b',c'\from P$, any line $l$, and any points $d_1,d_2\from l$, such
that $a \apart a'$ and $b \apart b'$ and $c \apart c'$ and $ab \meets_{d_1}
a'b'$ and $bc \meets_{d_2} b'c'$ and $ca \parallel c'a'$ and $ca,c'a'
\preparallel l$ and $aa' \parallel cc'$.

\ind Then $aa',bb' \liesin P$.

\ind Now $ab \apart a'b'$ and $bc \apart b'c'$, so by theorem~1.6 $aa' \apart
bb'$ and $cc' \apart bb'$.

\ind Suppose $aa' \meets bb'$.

\iind Choose the point $o$ such that $aa' \meets_o bb'$.

\iind By part~(i) $o \in cc'$.

\iind But $o \in aa',cc'$ contradicts $aa' \parallel cc'$.

\ind This rules out $aa' \meets bb'$.

\ind Hence by theorem~2.33(iii) $aa' \parallel bb'$.

\ind Hence by theorem~3.2(i) $cc' \parallel bb'$.

This shows that $\forall P\ \forall^\text{cl} a,b,c\from P\ \forall^\text{cl}
a',b',c'\from P\ \forall l\ \forall d_1,d_2\from l\ \forall o\ (a \apart a' \and
b \apart b' \and c \apart c' \and ab \meets_{d_1} a'b' \and bc \meets_{d_2} b'c'
\and ca \parallel c'a' \and ca,c'a' \preparallel l \and aa' \parallel cc' \imp
aa',cc' \parallel bb')$. \qed }

\subhead{3.4. Vectors and proportion}
Within Euclidean incidence-order geometry we can define a relation of vectors
and proportion applicable to \i{parallel} vectors.

\defn A \i{vector} $\vec ab$ is a pair of points $(a,b)$.

\medskip\f
I shall use the variables $\u,\v,\w,\x,\y,\z$, possibly with primes or
asterisks, to range over vectors.

\medskip\f
Equality and apartness relations for vectors are defined below; first we define
preliminary equality relations, $\congA$ and $\congB$, which apply only under
restrictions.

\defn Define a binary relation $\congA$ between vectors by
$$ \vec ab \congA \vec cd \iff a,d \apart b,c \and ab \parallel cd \and
ac \parallel bd. $$

\medskip\f
The main limitation of this definition is that it does not apply to the case
where $a,b,c,d$ are collinear.

\theorem 3.23.

\item{(i)} $\forall^\#a,b\ \forall c\out ab\ \exists!d\ \vec ab \congA \vec cd$

\item{(ii)} $\forall a,b,c,d\ (\vec ab \congA \vec cd \imp \vec ba \congA \vec
dc)$

\item{(iii)} $\forall a,b,c,d\ (\vec ab \congA \vec cd \imp \vec ac \congA
\vec bd)$

\item{(iv)} $\forall a,b,c,d,e,f\ (\vec ab \congA \vec cd \congA \vec ef \imp
(a \apart e \iff b \apart f))$

\item{(v)} $\forall a,b,c,d\ (\vec ab \congA \vec cd \imp \vec cd \congA \vec
ab)$

\item{(vi)} $\forall a,b,c,d,e,f\ (\vec ab \congA \vec cd \congA \vec ef \and
ab \apart ef \imp \vec ab \congA \vec ef)$

\item{(vii)} $\forall a,b,c,d,e,f\ (\vec ab \congA \vec de \and \vec bc
\congA \vec ef \and a \apart c \and ac \apart df \imp \vec ac
\congA \vec df)$

\item{(viii)} $\forall a,b,c,a',b',c'\ (\vec a{a'} \congA \vec b{b'} \congA \vec
c{c'} \imp (a,b,c \cl \iff \newline a',b',c' \cl))$

\item{(ix)} $\forall a,b,c,d,a',b',c',d'\ (\vec a{a'} \congA \vec b{b'}
\congA \vec c{c'} \congA \vec d{d'} \imp (a,b,c,d \cp \iff a',b',c',d' \cp))$

\item{(x)} $\forall a,b,c,d\ (\vec ab \congA \vec cd \imp \exists! P\ a,b,c,d
\in P)$

\item{(xi)} $\forall a,b,c,d,e,f\ (\vec ab \congA \vec de \and \vec ac
\congA \vec df \and \B(a,b,c) \imp \B(d,e,f))$

\item{(xii)} $\forall P,Q\ \forall l,m\ \forall a,b,c,d\ (l \parallel m \and P
\parallel Q \and a \in l,P \and b \in m,P \and {c \in l,Q} \and {d \in m,Q}
\imp \vec ab \congA \vec cd)$

\indentedlayout{

\proof

(i)

Consider any points $a,b,c$ such that $a \apart b$ and $c \out ab$.

\ind By axiom~3.1 choose a line $l$ such that $c \in l$ and $ab \parallel l$.

\ind Choose a plane $P$ such that $ab,l \liesin P$.

\ind Then $a,b,c \in P$.

\ind We also have $a \apart c$ and $b \out ac$,

\ind so by axiom~3.1 choose a line $m$ such that $b \in m$ and $ac \parallel
m$.

\ind Now $ac \liesin P$, so by theorem~2.36(viii) $m \liesin P$.

\ind Also $ab \meets_a ac$, so by theorem~3.2(v) $l \meets m$,

\ind so choose the point $d$ such that $l \meets_d m$.

\ind Then $d \in l,m$, so $d \apart b,c$,

\ind so $ab \parallel l = cd$ and $ac \parallel m = bd$.

\ind This establishes $\vec ab \congA \vec cd$.

\ind Thus $\exists d\ \vec ab \congA \vec cd$.

\ind Consider any points $d_1,d_2$ such that $\vec ab \congA \vec c{d_1},\vec
c{d_2}$.

\iind Then $ab \parallel cd_1,cd_2$,

\iind so by theorem~3.3(i) $cd_1=cd_2$.

\iind Similarly $ac \parallel bd_1,bd_2$,

\iind so by theorem~3.3(i) $bd_1=bd_2$.

\iind Since $ab \parallel cd_1$ and $ac \parallel bd_1$ theorem~2.36(viii)
gives $cd_1,bd_1 \liesin P$,

\iind so since $ab \meets_a ac$ theorem~3.2(v) gives $cd_1 \meets bd_1$,

\iind but $d_1,d_2 \in cd_1,bd_1$,

\iind so $d_1=d_2$.

\ind This shows that $\exists^{\le1} d\ \vec ab \congA \vec cd$.

\ind Thus $\exists!d\ \vec ab \congA \vec cd$.

This shows that $\forall^\#a,b\ \forall c\out ab\ \exists!d\ \vec ab \congA \vec
cd$

\medbreak

(ii,iii) are immediate from the definition.

\medbreak

The next five parts will be proved in the order (v, viii, vi, iv, vii).

\medbreak

(v) is immediate from the definition.

\medbreak

(viii)

Consider any points $a,b,c,a',b',c'$ such that $\vec a{a'} \congA \vec b{b'}
\congA \vec c{c'}$ and $a,b,c$ are contralinear.

\ind Then $a' \apart b'$ and $b' \apart c'$ and $ab \parallel a'b'$ and $bc
\parallel b'c'$,

\ind so by theorem~3.4(iv) $ab \preparallel a'b'$ and $bc \preparallel b'c'$.

\ind Since $a'b' \preparallel ab \meets_b bc \preparallel b'c'$
theorem~3.4(x) gives $a'b' \apart b'c'$,

\ind so since $b' \in b'c'$ axiom~1.3 gives $a' \out b'c'$,

\ind i.e., $a',b',c'$ are contralinear.

This shows that $\forall a,b,c,a',b',c'\ (\vec a{a'} \congA \vec b{b'} \congA
\vec c{c'} \and a,b,c \cl \imp a',b',c' \cl)$.

The converse follows using part~(ii).

\medbreak

(vi)

First we prove it under the supplementary condition that the points $a,c,e$ are
contralinear; then we prove it in general.

Consider any points $a,b,c,d,e,f$ such that $\vec ab \congA \vec cd \congA \vec
ef$ and $ab \apart ef$ and $a,c,e$ are contralinear.

\ind By part~(viii) $b,d,f$ are contralinear.

\ind Also $a \apart b$ and $c \apart d$ and $e \apart f$ and $ab \parallel cd$
and $cd \parallel ef$,

\ind so by theorem~3.2(i) $ab \parallel ef$.

\ind Also $\apart\!(a,c,e)$ and $\apart\!(b,d,f)$,

\ind so since $ab \apart ef$ theorem~1.6 gives $ae \apart bf$.

\ind Hence since $ac \parallel bd$ and $ce \parallel df$ theorem~3.19(ii) gives
$ae \parallel bf$.

\ind Thus $\vec ab \congA \vec ef$.

This shows that $\forall a,b,c,d,e,f\ (\vec ab \congA \vec cd \congA \vec ef
\and ab \apart ef \and a,c,e \cl \imp \vec ab \congA \vec ef)$.~$(*)$

Consider any points $a,b,c,d,e,f$ such that $\vec ab \congA \vec cd \congA \vec
ef$ and $ab \apart ef$.

\ind Then $a \apart b$ and $c \apart d$ and $e \apart f$ and $a \apart c$ and
$c \apart e$.

\ind Also $ab \parallel cd \parallel ef$, so by theorem~3.2(i)
$ab \parallel ef$, so $a \apart e$.

\ind By theorem~2.10(ii) choose a point $g \out ab,cd,ef,ac,ce,ae$.

\ind By part~(i) choose the point $h$ such that $\vec ab \congA \vec gh$.

\ind Now $\vec gh \congA \vec ab \congA \vec cd$ and $g \apart h$ and $gh
\apart cd$ and $g,a,c$ are contralinear,

\ind so by $(*)$ $\vec gh \congA \vec cd$.

\ind Then $\vec gh \congA \vec cd \congA \vec ef$ and $gh \apart ef$ and
$g,c,e$ are contralinear,

\ind so by $(*)$ $\vec gh \congA \vec ef$.

\ind Then $\vec ab \congA \vec gh \congA \vec ef$ and $ab \apart ef$ and
$a,g,e$ are contralinear,

\ind so by $(*)$ $\vec ab \congA \vec ef$.

This shows that $\forall a,b,c,d,e,f\ (\vec ab \congA \vec cd \congA \vec ef
\and ab \apart ef \imp \vec ab \congA \vec ef)$.

\medbreak

(iv)

Consider any points $a,b,c,d,e,f$ such that $\vec ab \congA \vec cd \congA \vec
ef$ and $a \apart e$.

\ind Then $a \apart b$ and $c \apart d$ and $e \apart f$.

\ind By theorem~2.10(ii) choose a point $g \out ab,cd,ef,ae$.

\ind By part~(i) choose the point $h$ such that $\vec ab \congA \vec gh$.

\ind Then $g \apart h$ and $gh \apart cd,ef$,

\ind so since $\vec gh \congA \vec ab \congA \vec cd \congA \vec ef$ part~(vi)
gives $\vec gh \congA \vec ef$.

\ind The points $a,g,e$ are contralinear, hence by part~(viii) so are $b,h,f$,

\ind so $b \apart f$.

This shows that $\forall a,b,c,d,e,f\ (\vec ab \congA \vec cd \congA \vec ef
\and a \apart e \imp b \apart f)$.

The converse follows using part~(ii).

\medbreak

(vii)

Consider any points $a,b,c,d,e,f$ such that $\vec ab \congA \vec de$ and $\vec
bc \congA \vec ef$ and $a \apart c$ and $ac \apart df$.

\ind By part~(iii) $\vec ad \congA \vec be$ and $\vec be \congA \vec cf$.

\ind Now $a \apart d$ and $c \apart f$,

\ind and by part~(iv) $d \apart f$,

\ind so by theorem~1.6 $ad \apart cf$.

\ind Hence by part~(vi) $\vec ad \congA \vec cf$,

\ind so by part~(iii) $\vec ac \congA \vec df$.

This shows that $\forall a,b,c,d,e,f\ (\vec ab \congA \vec de \and \vec bc
\congA \vec ef \and a \apart c \and ac \apart df \imp \vec ac \congA \vec df)$.

\medbreak

(ix)

Consider any points $a,b,c,d,a',b',c',d'$ such that $\vec a{a'} \congA \vec
b{b'} \congA \vec c{c'} \congA \vec d{d'}$ and $a,b,c,d$ are contraplanar.

\ind Then $a,b,c$ are contralinear,

\ind and by part~(viii) so are $a',b',c'$,

\ind so $ab \meets_b bc$ and $a'b' \meets_{b'} b'c'$.

\ind Also $c' \apart d'$ and $ab \parallel a'b'$ and $bc \parallel b'c'$ and
$cd \parallel c'd'$,

\ind so by theorem~3.4(iv) $ab \preparallel a'b'$ and $bc \preparallel b'c'$
and $cd \preparallel c'd'$,

\ind so by theorem~3.8(iv) $abc \preparallel a'b'c'$.

\ind Since $a'b'c' \preparallel abc \meets_c cd \preparallel c'd'$,
theorem~3.5(vi) and theorem~3.4(viii) give $a'b'c' \meets c'd'$,

\ind so $c'd' \liesout a'b'c'$,

\ind so $d' \out a'b'c'$,

\ind i.e., $a',b',c',d'$ are contraplanar.

This shows that $\forall a,b,c,d,a',b',c',d'\ (\vec a{a'} \congA \vec b{b'}
\congA \vec c{c'} \congA \vec d{d'} \and a,b,c,d \cp \imp a',b',c',d' \cp)$.

The converse follows using part~(ii).

\medbreak

(x)

Consider any points $a,b,c,d$ such that $\vec ab \congA \vec cd$.

\ind Then $a \apart b$ and $c \apart d$ and $ab \parallel cd$,

\ind so choose a plane $P$ such that $ab,cd \liesin P$.

\ind Then $a,b,c,d \in P$,

\ind so $\exists P\ a,b,c,d \in P$.

\ind Consider any planes $P_1,P_2$ such that $a,b,c,d \in P_1,P_2$.

\iind Since $ab \parallel cd$ we have $a \out cd$,

\iind so $P_1 = acd = P_2$.

\ind This shows that $\exists^{\le1} P\ a,b,c,d \in P$.

\ind Thus $\exists! P\ a,b,c,d \in P$.

This shows that $\forall a,b,c,d\ (\vec ab \congA \vec cd \imp \exists! P\
a,b,c,d \in P)$.

\medbreak

(xi)

Consider any points $a,b,c,d,e,f$ such that $\vec ab \congA \vec de$ and $\vec
ac \congA \vec df$ and $\B(a,b,c)$.

\ind Then $a,e \apart b,d$ and $a,f \apart c,d$.

\ind By part~(x) choose the plane $P$ such that $a,b,d,e \in P$ and the plane
$P'$ such that $a,c,d,f \in P'$.

\ind Then $c \in ab \liesin P$,

\ind and since $ad \parallel cf$ we have $c \out ad$ and $a \out cf$,

\ind so $P = acd = P'$,

\ind so $a,b,c,d,e,f \in P$.

\ind Now $de \parallel ab = ac \parallel df$,

\ind so by theorem~3.3(i) $de = df$, i.e., $f \in de$.

\ind We already know $ad \parallel be,cf$.

\ind Also, $f \out ac = bc$, so $b \out cf$, so $be \apart cf$,

\ind so by theorem~3.2(i) $be \parallel cf$.

\ind Then
$$\eqqalign\quad{
e &\sim_{ad,P} b &\text{by theorem~2.37(ii)} \cr
&\sim_{ad,P} c &\text{by theorem~2.17(vii), since $\B(a,b,c)$ and $c \out ad$}
\cr
&\sim_{ad,P} f &\text{by theorem~2.37(ii),} \cr
}$$

\ind so $e \out ad$, so $ad \apart de$, so by theorem~2.23(vi) $e \sim_d f$.

\ind Similarly
$$\eqqalign\quad{
e &\sim_{cf,P} b &\text{by theorem~2.37(ii)} \cr
&\sim_{cf,P} a &\text{by theorem~2.17(vii), since $\B(a,b,c)$ and $a \out cf$}
\cr
&\sim_{cf,P} d &\text{by theorem~2.37(ii),} \cr
}$$

\ind so $e \out cf$, so $cf \apart de$, so by theorem~2.23(vi) $e \sim_f d$.

\ind Thus by theorem~2.23(x) $\B(d,e,f)$.

This shows that $\forall a,b,c,d,e,f\ (\vec ab \congA \vec de \and \vec ac
\congA \vec df \and \B(a,b,c) \imp \B(d,e,f))$.

\medbreak

(xii)

Consider any planes $P,Q$, any lines $l,m$, and any points $a,b,c,d$, such that
$l \parallel m$ and $P \parallel Q$ and $a \in l,P$ and $b \in m,P$ and $c \in
l,Q$ and $d \in m,Q$.

\ind Since $l \parallel m$ choose a plane $R$ such that $l,m \liesin R$.

\ind Then $a,b,c,d \in R$.

\ind Since $l \parallel m$ and $P \parallel Q$ we have $a,d \apart b,c$,

\ind so $ab \liesin P,R$ and $cd \liesin Q,R$.

\ind Since $P \parallel Q$ we have $a,b \out Q$ and $c,d \out P$,

\ind so $P,Q \apart R$.

\ind Thus $P \meets_{ab} R$ and $Q \meets_{cd} R$,

\ind so by theorem~2.36(vi) $ab \parallel cd$.

\ind We also have $ac = l \parallel m = bd$.

\ind Thus $\vec ab \congA \vec cd$.

This shows that $\forall P,Q\ \forall l,m\ \forall a,b,c,d\ (l \parallel m \and
P \parallel Q \and a \in l,P \and b \in m,P \and {c \in l,Q} \and {d \in m,Q}
\imp \vec ab \congA \vec cd)$. \qed }

\defn Define a binary relation $\congB$ between vectors by
$$ \vec ab \congB \vec cd \iff \exists e,f\ (\vec ab \congA \vec ef \and \vec
ef \congA \vec cd). $$

\medskip\f
This relation is an improvement on $\congA$, in that it covers the case where
$a,b,c,d$ are collinear. However, it still does not cover the case where $a=b$
or $c=d$.

\theorem 3.24.

\item{(i)} $\forall^\#a,b\ \forall c\ \exists!d\ \vec ab \congB \vec cd$

\item{(ii)} $\forall a,b,c,d\ (\vec ab \congB \vec cd \imp \vec ba \congB \vec
dc)$

\item{(iii)} $\forall a,b,c,d\ (\vec ab \congB \vec cd \imp (a \apart c \iff b
\apart d))$

\item{(iv)} $\forall^\#a,b\ \vec ab \congB \vec ab$

\item{(v)} $\forall a,b,c,d\ (\vec ab \congB \vec cd \imp \vec cd \congB \vec
ab)$

\item{(vi)} $\forall a,b,c,d,e,f\ (\vec ab \congB \vec cd \and \vec cd \congB
\vec ef \imp \vec ab \congB \vec ef)$

\item{(vii)} $\forall a,b,c,d\ (\vec ab \congB \vec cd \imp a \apart b \and c
\apart d \and ab \preparallel cd)$

\item{(viii)} $\forall a,b,c,d\ (\vec ab \congA \vec cd \iff a \apart b \and
c \apart d \and ab \apart cd \and \vec ab \congB \vec cd)$

\item{(ix)} $\forall a,b,c,a',b',c'\ (a \apart c \and \vec ab \congB
\vec{a'}{b'} \and \vec bc \congB \vec{b'}{c'} \imp \vec ac \congB
\vec{a'}{c'})$

\item{(x)} $\forall a,b,c,a',b',c'\ (\vec ab \congB \vec{a'}{b'} \and \vec ac
\congB \vec{a'}{c'} \imp (a,b,c \cl \iff \newline a',b',c' \cl))$

\item{(xi)} $\forall a,b,c,d,a',b',c',d'\ (\vec ab \congB \vec{a'}{b'} \and \vec
ac \congB \vec{a'}{c'} \and \vec ad \congB \vec{a'}{d'} \imp \newline (a,b,c,d
\cp \iff a',b',c',d' \cp))$

\item{(xii)} $\forall l\ \forall a,b,c,d\ (\vec ab \congB \vec cd \and a,b,c \in
l \imp d \in l)$

\item{(xiii)} $\forall P\ \forall a,b,c,d\ (\vec ab \congB \vec cd \and a,b,c
\in P \imp d \in P)$

\item{(xiv)} $\forall a,b,c,d\ (b \sim_a c \and \vec ab \congB \vec cd \imp
\B(a,c,d))$

\item{(xv)} $\forall a,b,c\ (\vec ab \congB \vec bc \imp \B(a,b,c))$

\item{(xvi)} $\forall a,a',b,b',c,c'\ (\vec ab \congB \vec{a'}{b'} \and \vec
ac \congB \vec{a'}{c'} \and \B(a,b,c) \imp \B(a',b',c'))$

\indentedlayout{

\proof

(i)

Consider any separate points $a,b$ and any point $c$.

\ind By theorem~3.8(i) choose the line $l$ such that $c \in l$ and $ab
\preparallel l$.

\ind By theorem~2.10(ii) choose a point $e \out ab,l$.

\ind By theorem~3.23(i) choose the point $f$ such that $\vec ab \congA \vec
ef$.

\ind Since $ab \preparallel l$ and $ab \parallel ef$ theorem~3.4(ii,iv,iii)
give $l \preparallel ef$.

\ind Since $e \out l$ we have $l \apart ef$.

\ind So by theorem~3.4(iv) $l \parallel ef$,

\ind so $c \out ef$,

\ind so by theorem~3.23(i) choose the point $d$ such that $\vec ef \congA
\vec cd$.

\ind This establishes that $\vec ab \congB \vec cd$.

\ind Thus $\exists d\ \vec ab \congB \vec cd$.

\ind Consider any points $d_1,d_2$ such that $\vec ab \congB \vec cd_1,\vec
cd_2$.

\iind Choose points $e_1,f_1,e_2,f_2$ such that $\vec ab \congA \vec{e_1}{f_1}$
and $\vec{e_1}{f_1} \congA \vec c{d_1}$ and $\vec ab \congA \vec{e_2}{f_2}$ and
$\vec{e_2}{f_2} \congA \vec c{d_2}$.

\iind Then $a \apart b$ and $e_1 \apart f_1$ and $e_2 \apart f_2$ and $c
\apart d_1$ and $c \apart d_2$.

\iind By theorem~2.10(ii) choose a point $a' \out ab,e_1f_1,e_2f_2,cd_1,cd_2$.

\iind By theorem~3.23(i) choose the point $b'$ such that $\vec ab \congA
\vec{a'}{b'}$.

\iind Then $a' \apart b'$ and $a'b' \apart e_1f_1, e_2f_2, cd_1, cd_2$.

\iind Since $\vec{a'}{b'} \congA \vec ab \congA \vec{e_1}{f_1} \congA \vec
c{d_1}$ theorem~3.23(vi) gives $\vec{a'}{b'} \congA \vec c{d_1}$.

\iind Similarly $\vec{a'}{b'} \congA \vec c{d_2}$.

\iind Then $a'b' \parallel cd_1$, so $c \out a'b'$,

\iind so by theorem~3.23(i) $d_1 = d_2$.

\ind This shows that $\exists^{\le1} d\ \vec ab \congB \vec cd$.

\ind Thus $\exists!d\ \vec ab \congB \vec cd$.

This shows that $\forall^\#a,b\ \forall c\ \exists!d\ \vec ab \congB \vec cd$.

\medbreak

(ii) follows immediately from theorem~3.23(ii).

\medbreak

(iii) follows immediately from theorem~3.23(iv).

\medbreak

(iv)

Consider any separate points $a,b$.

\ind By theorem~2.10(ii) choose a point $c \out ab$.

\ind By theorem~3.23(i) choose the point $d$ such that $\vec ab \congA
\vec cd$.

\ind Then $\vec ab \congB \vec ab$.

This shows that $\forall^\#a,b\ \vec ab \congB \vec ab$.

\medbreak

(v) follows immediately from theorem~3.23(v).

\medbreak

(vi)

Consider any points $a,b,c,d,e,f$ such that $\vec ab \congB \vec cd$ and $\vec
cd \congB \vec ef$.

\ind Choose points $g_1,h_1,g_2,h_2$ such that $\vec ab \congA \vec{g_1}{h_1}
\congA \vec cd \congA \vec{g_2}{h_2} \congA \vec ef$.

\ind Then $a \apart b$ and $g_1 \apart h_1$ and $c \apart d$ and $g_2 \apart
h_2$ and $e \apart f$.

\ind By theorem~2.10(ii) choose a point $g \out ab,g_1h_1,cd,g_2h_2,ef$.

\ind By theorem~3.23(i) choose the point $h$ such that $\vec ab \congA \vec
gh$.

\ind Then $g \apart h$ and $gh \apart g_1h_1,cd,g_2h_2,ef$.

\ind Since $\vec gh \congA \vec ab \congA \vec{g_1}{h_1} \congA \vec cd \congA
\vec{g_2}{h_2} \congA \vec ef$ theorem~3.23(vi) gives $\vec gh \congA \vec
ef$.

\ind Thus $\vec ab \congB \vec ef$.

This shows that $\forall a,b,c,d,e,f\ (\vec ab \congB \vec cd \and \vec cd
\congB \vec ef \imp \vec ab \congB \vec ef)$.

\medbreak

(vii)

Consider any points $a,b,c,d$ such that $\vec ab \congB \vec cd$.

\ind Choose points $e,f$ such that $\vec ab \congA \vec ef \congA \vec cd$.

\ind Then $a \apart b$ and $e \apart f$ and $c \apart d$.

\ind Also $ab \parallel ef \parallel cd$,

\ind so $ab \preparallel cd$.

This shows that $\forall a,b,c,d\ (\vec ab \congB \vec cd \imp a \apart b \and c
\apart d \and ab \preparallel cd)$.

\medbreak

(viii)

Consider any points $a,b,c,d$.

\ind Suppose $\vec ab \congA \vec cd$.

\iind Then $a \apart b$ and $c \apart d$ and $ab \parallel cd$,

\iind so $ab \apart cd$.

\iind By theorem~2.10(ii) choose a point $e \out ab,cd$.

\iind By theorem~3.23(i) choose the point $f$ such that $\vec ab \congA
\vec ef$.

\iind Then $e \apart f$ and $ef \apart cd$,

\iind so by theorem~3.23(v,vi) $\vec ef \congA \vec cd$.

\iind Thus $\vec ab \congB \vec cd$.

\ind This shows that $\vec ab \congA \vec cd \imp a \apart b \and c \apart d
\and ab \apart cd \and \vec ab \congB \vec cd$.

\ind Conversely suppose $a \apart b$ and $c \apart d$ and $ab \apart cd$ and
$\vec ab \congB \vec cd$.

\iind Choose points $e,f$ such that $\vec ab \congA \vec ef \congA \vec cd$.

\iind Then $e \apart f$.

\iind By theorem~2.10(ii) choose a point $g \out ab,cd,ef$.

\iind By theorem~3.23(i) choose the point $h$ such that $\vec ab \congA \vec
gh$.

\iind Then $g \apart h$ and $gh \apart cd,ef$,

\iind so since $\vec gh \congA \vec ab \congA \vec ef \congA \vec cd$
theorem~3.23(vi) gives $\vec gh \congA \vec cd$.

\iind Since $ab \apart cd$ and $\vec ab \congA \vec gh \congA \vec cd$
theorem~3.23(vi) gives $\vec ab \congA \vec cd$.

\ind This shows that $a \apart b \and c \apart d \and ab \apart cd \and \vec ab
\congB \vec cd \imp \vec ab \congA \vec cd$.

This shows that $\forall a,b,c,d\ (\vec ab \congA \vec cd \iff a \apart b \and c
\apart d \and ab \apart cd \and \vec ab \congB \vec cd)$.

\medbreak

(ix)

Consider any points $a,b,c,a',b',c'$ such that $a \apart c$ and $\vec ab \congB
\vec{a'}{b'}$ and $\vec bc \congB \vec{b'}{c'}$.

\ind By part~(vii) $a \apart b$ and $a' \apart b'$ and $b \apart c$ and $b'
\apart c'$.

\ind By theorem~3.8(i) choose the line $l$ such that $b \in l$ and $ac
\preparallel l$.

\ind By theorem~2.10(ii) choose a point $b'' \out ab,bc,a'b',b'c',l$.

\ind By theorem~3.23(i) choose the point $a''$ such that $\vec ab \congA
\vec{a''}{b''}$,

\ind and the point $c''$ such that $\vec bc \congA \vec{b''}{c''}$.

\ind Then $a \apart a''$ and $b \apart b''$ and $c \apart c''$ and $a'' \apart
b''$ and $b'' \apart c''$ and $a'b' \apart a''b''$ and $b'c' \apart b''c''$,

\ind Since $\vec{a'}{b'} \congB \vec ab\congA \vec{a''}{b''}$ and $\vec{b'}{c'}
\congB \vec bc \congA \vec{b''}{c''}$ parts~(viii,vi) give $\vec{a'}{b'} \congB
\vec{a''}{b''}$ and $\vec{b'}{c'} \congB \vec{b''}{c''}$,

\ind so by part~(viii) again $\vec{a'}{b'} \congA \vec{a''}{b''}$ and
$\vec{b'}{c'} \congA \vec{b''}{c''}$.

\ind Thus $a' \apart a''$ and $b' \apart b''$ and $c' \apart c''$.

\ind By theorem~3.23(iii) $\vec a{a''} \congA \vec b{b''} \congA \vec c{c''}$
and $\vec{a'}{a''} \congA \vec{b'}{b''} \congA \vec{c'}{c''}$,

\ind so since $a \apart c$ theorem~3.23(iv) gives $a'' \apart c''$, so $a'
\apart c'$.

\ind Since $b'' \out l$ we have $bb'' \apart l$, so $bb'' \meets_b l$.

\ind Since $aa'' \parallel bb'' \meets l \preparallel ac$ theorem~3.4(iv,x) give
$aa'' \apart ac$,

\ind so $a'' \out ac$, so $ac \apart a''c''$,

\ind so since $a,c'' \apart a'',c$ theorem~1.6 gives $aa'' \apart cc''$,

\ind so since $\vec a{a''} \congA \vec b{b''} \congA \vec c{c''}$
theorem~3.23(vi) gives $\vec a{a''} \congA \vec c{c''}$,

\ind so by theorem~3.23(iii) $\vec ac \congA \vec{a''}{c''}$.

\ind Similarly $\vec{a'}{c'} \congA \vec{a''}{c''}$.

\ind Thus $\vec ac \congB \vec{a'}{c'}$.

This shows that $\forall a,b,c,a',b',c'\ (a \apart c \and \vec ab \congB
\vec{a'}{b'} \and \vec bc \congB \vec{b'}{c'} \imp \vec ac \congB
\vec{a'}{c'})$.

\medbreak

(x)

Consider any points $a,b,c,a',b',c'$ such that $\vec ab \congB \vec{a'}{b'}$ and
$\vec ac \congB \vec{a'}{c'}$ and $a,b,c$ are contralinear.

\ind By part~(vii) $a' \apart b',c'$ and $ab \preparallel a'b'$ and $ac
\preparallel a'c'$,

\ind so by theorem~3.8(v) $a',b',c'$ are contralinear.

This shows that $\forall a,b,c,a',b',c'\ (\vec ab \congB \vec{a'}{b'} \and \vec
ac \congB \vec{a'}{c'} \and a,b,c \cl \imp a',b',c' \cl)$.

The converse follows from this with the help of part~(v).

\medbreak

(xi)

Consider any points $a,b,c,d,a',b',c',d'$ such that $\vec ab \congB
\vec{a'}{b'}$ and $\vec ac \congB \vec{a'}{c'}$ and $\vec ad \congB
\vec{a'}{d'}$ and $a,b,c,d$ are contraplanar.

\ind By part~(vii) $a' \apart b',c',d'$ and $ab \preparallel a'b'$ and $ac
\preparallel a'c'$ and $ad \preparallel a'd'$,

\ind so by theorem~3.8(vi) $a',b',c',d'$ are contraplanar.

This shows that $\forall a,b,c,d,a',b',c',d'\ (\vec ab \congB \vec{a'}{b'} \and
\vec ac \congB \vec{a'}{c'} \and \vec ad \congB \vec{a'}{d'} \and \newline
a,b,c,d \cp \imp a',b',c',d' \cp)$.

The converse follows from this with the help of part~(v).

\medbreak

(xii)

Consider any line $l$ and any points $a,b,c,d$ such that $\vec ab \congB \vec
cd$ and $a,b,c \in l$.

\ind By part~(vii) $a \apart b$ and $c \apart d$ and $ab \preparallel cd$,

\ind so since $c \in l = ab$ and $c \in cd$ theorem~3.8(i) gives $l = cd$,

\ind so $d \in l$.

This shows that $\forall l\ \forall a,b,c,d\ (\vec ab \congB \vec cd \and a,b,c
\in l \imp d \in l)$.

\medbreak

(xiii)

Consider any plane $P$ and any points $a,b,c,d$ such that $\vec ab \congB \vec
cd$ and $a,b,c \in P$.

\ind By part~(vii) $a \apart b$ and $c \apart d$ and $ab \preparallel cd$,

\ind so $ab \liesin P$,

\ind so since $c \in P,cd$ theorem~3.4(xi) gives $cd \liesin P$,

\ind so $d \in P$.

This shows that $\forall P\ \forall a,b,c,d\ (\vec ab \congB \vec cd \and a,b,c
\in P \imp d \in P)$.

\medbreak

(xiv)

Consider any points $a,b,c,d$ and $b \sim_a c$ and $\vec ab \congB \vec cd$.

\ind Then $a \apart b,c$ and $c \in ab$.

\ind By part~(vii) $c \apart d$ and $ab \preparallel cd$,

\ind so since $c \in ab,cd$ theorem~3.8(i) gives $ab = cd$.

\ind Choose points $e,f$ such that $\vec ab \congA \vec ef \congA \vec cd$.

\ind Then $e \apart a,c,f$ and $b \apart f$.

\ind By theorem~3.23(x) choose the plane $P$ such that $a,b,e,f \in P$.

\ind Then $c,d \in ab \liesin P$.

\ind Now $ab \parallel ef$, so $e \out ab$, so $b \out ae$,

\ind so $ae \apart ab$, so since $b \sim_a c$ theorem~2.23(vi) gives
$b \sim_{ae,P} c$.

\ind Also $ae \parallel bf$, so by theorem~2.37(ii) $b \sim_{ae,P} f$.

\ind Thus $f \sim_{ae,P} b \sim_{ae,P} c$.

\ind Moreover $ac = ab \parallel ef$, so by theorem~2.37(ii) $a \sim_{ef,P} c$.

\ind Hence by theorem~2.24(ii) $a \simapart_{ec,P} f$.

\ind Also $ec \parallel fd$, so by theorem~2.37(ii) $f \sim_{ec,P} d$.

\ind Thus $a \simapart_{ec,P} f \sim_{ec,P} d$.

\ind Since $e \out ab$ we have $ec \apart ab$, so $ec \meets_c ab$,

\ind so by theorem~2.17(xiii) $\B(a,c,d)$.

This shows that $\forall a,b,c,d\ (b \sim_a c \and \vec ab \congB \vec cd \imp
\B(a,c,d))$.

\medbreak

(xv)

Consider any points $a,b,c$ such that $\vec ab \congB \vec bc$.

\ind By part~(vii) $a \apart b$,

\ind so $b \sim_a b$,

\ind so by part~(xiv) $\B(a,b,c)$.

This shows that $\forall a,b,c\ (\vec ab \congB \vec bc \imp \B(a,b,c))$.

\medbreak

(xvi)

Consider any points $a,a',b,b',c,c'$ such that $\vec ab \congB \vec{a'}{b'}$ and
$\vec ac \congB \vec{a'}{c'}$ and $\B(a,b,c)$.

\ind Choose points $d,e$ such that $\vec ab \congA \vec de$ and $\vec de
\congA \vec{a'}{b'}$,

\ind and choose points $d',f'$ such that $\vec ac \congA \vec{d'}{f'}$ and
$\vec{d'}{f'} \congA \vec{a'}{c'}$.

\ind Now $ab=ac$ and $a' \apart b',c'$ and $d \apart e$ and $d' \apart f'$.

\ind By theorem~2.10(ii) choose a point $a'' \out ab,a'b',a'c',de,d'f'$.

\ind By theorem~3.23(i) choose the point $b''$ such that $\vec ab \congA
\vec{a''}{b''}$,

\ind and choose the point $c''$ such that $\vec ac \congA \vec{a''}{c''}$.

\ind Then $a'' \apart b'',c''$ and $a''b'' \apart de,a'b'$ and $a''c'' \apart
d'f',a'c'$,

\ind so since $\vec{a''}{b''} \congA \vec ab \congA \vec de \congA \vec{a'}{b'}$
theorem~3.23(vi) gives $\vec{a''}{b''} \congA \vec{a'}{b'}$.

\ind Similarly since $\vec{a''}{c''} \congA \vec ac \congA \vec{d'}{f'} \congA
\vec{a'}{c'}$ theorem~3.23(vi) gives $\vec{a''}{c''} \congA \vec{a'}{c'}$.

\ind Since $\vec ab \congA \vec{a''}{b''}$ and $\vec ac \congA \vec{a''}{c''}$
theorem~3.23(xi) gives $\B(a'',b'',c'')$,

\ind so since $\vec{a''}{b''} \congA \vec{a'}{b'}$ and $\vec{a''}{c''} \congA
\vec{a'}{c'}$ theorem~3.23(xi) gives $\B(a',b',c')$.

This shows that $\forall a,a',b,b',c,c'\ (\vec ab \congB \vec{a'}{b'} \and \vec
ac \congB \vec{a'}{c'} \and \B(a,b,c) \imp \B(a',b',c'))$. \qed }

\defn Define a binary relation $=$ between vectors by
$$ \vec ab = \vec cd \iff \exists e,f\ (\vec ae \congB \vec cf \and \vec
eb \congB \vec fd). $$

\medskip\f
This is our final definition of equality. It applies even if $a=b$ or $c=d$.

\theorem 3.25.

\item{(i)} $\forall a,b,c\ \exists!d\ \vec ab = \vec cd$

\item{(ii)} $\forall a,b,c,d\ (\vec ab = \vec cd \imp \vec ba = \vec
dc)$

\item{(iii)} $\forall a,b,c,d\ (\vec ab = \vec cd \imp (a \apart b \iff c
\apart d))$

\item{(iv)} $\forall a,b,c,d\ (\vec ab = \vec cd \imp (a \apart c \iff b
\apart d))$

\item{(v)} $\forall a,b\ \vec aa = \vec bb$

\item{(vi)} $\forall a,b\ \vec ab = \vec ab$

\item{(vii)} $\forall a,b,c,d\ (\vec ab = \vec cd \imp \vec cd = \vec
ab)$

\item{(viii)} $\forall a,b,c,d,e,f\ (\vec ab = \vec cd \and \vec cd =
\vec ef \imp \vec ab = \vec ef)$

\item{(ix)} $\forall a,b,c,a',b',c'\ (\vec ab = \vec{a'}{b'} \and \vec bc
= \vec{b'}{c'} \imp \vec ac = \vec{a'}{c'})$

\item{(x)} $\forall a,b,c,d\ (\vec ab \congB \vec cd \iff a \apart b \and
\vec ab = \vec cd)$

\item{(xi)} $\forall a,b,c,a',b',c'\ (\vec ab = \vec{a'}{b'} \and \vec ac
= \vec{a'}{c'} \imp (a,b,c \cl \iff \newline a',b',c' \cl))$

\item{(xii)} $\forall a,b,c,d,a',b',c',d'\ (\vec ab = \vec{a'}{b'} \and \vec ac
= \vec{a'}{c'} \and \vec ad = \vec{a'}{d'} \imp \newline (a,b,c,d \cp \iff
a',b',c',d' \cp))$

\item{(xiii)} $\forall l\ \forall a,b,c,d\ (\vec ab = \vec cd \and a,b,c \in
l \imp d \in l)$

\item{(xiv)} $\forall P\ \forall a,b,c,d\ (\vec ab = \vec cd \and a,b,c \in
P \imp d \in P)$

\item{(xv)} $\forall l,m\ \forall a,b,c,d\ (\vec ab = \vec cd \and a,b \in l
\and c \in m \and l \preparallel m \imp d \in m)$

\item{(xvi)} $\forall P,Q\ \forall a,b,c,d\ (\vec ab = \vec cd \and a,b \in P
\and c \in Q \and P \preparallel Q \imp d \in Q)$

\item{(xvii)} $\forall a,a',b,b',
c,c'\ (\vec ab = \vec{a'}{b'} \and \vec ac = \vec{a'}{c'} \and \B(a,b,c) \imp
\B(a',b',c'))$

\item{(xviii)} $\forall P,Q\ \forall l,m\ \forall a,b,c,d\ (l \liesout P \and l
\preparallel m \and P \preparallel Q \and a \in l,P \and b \in m,P \and {c \in
l,Q} \and {d \in m,Q} \imp \vec ab = \vec cd)$

\item{(xix)} $\forall l,m,l',m'\ \forall a,b,c,d\ (l \apart l' \and l
\preparallel m \and l' \preparallel m' \and a \in l,l' \and b \in m,l' \and {c
\in l,m'} \and {d \in m,m'} \imp \vec ab = \vec cd)$

\indentedlayout{

\proof I shall prove parts~(vii,x,iii) before the others.

(vii) follows immediately from theorem~3.24(v).

\medbreak

(x)

Consider any points $a,b,c,d$.

\ind Suppose $a \apart b$ and $\vec ab = \vec cd$.

\iind Choose points $e,f$ such that $\vec ae \congB \vec cf$ and $\vec eb
\congB \vec fd$.

\iind Then by theorem~3.24(ix) $\vec ab \congB \vec cd$.

\ind This shows that $a \apart b \and \vec ab = \vec cd \imp \vec ab \congB
\vec cd$.

\ind Conversely suppose $\vec ab \congB \vec cd$.

\iind By theorem~3.24(vii) $a \apart b$.

\iind By theorem~2.7(vi) choose a point $e \apart a,b$.

\iind By theorem~3.24(i) choose the point $f$ such that $\vec ae \congB \vec
cf$.

\iind Then by theorem~3.24(ii) $\vec ea \congB \vec fc$.

\iind Hence by theorem~3.24(ix) $\vec eb \congB \vec fd$.

\iind Thus $\vec ab = \vec cd$.

\ind This shows that $\vec ab \congB \vec cd \imp a \apart b \and \vec ab
= \vec cd$.

Thus $\forall a,b,c,d\ (\vec ab \congB \vec cd \iff a \apart b \and \vec ab =
\vec cd)$.

\medbreak

(iii)

Consider any points $a,b,c,d$ such that $\vec ab = \vec cd$ and $a \apart b$.

\ind By part~(x) $\vec ab \congB \vec cd$,

\ind so by theorem~3.24(vii) $c \apart d$.

This shows that $\forall a,b,c,d\ (\vec ab = \vec cd \and a \apart b \imp c
\apart d)$.

Hence by part~(vii) $\forall a,b,c,d\ (\vec ab = \vec cd \and c \apart d \imp a
\apart b)$.

This gives $\forall a,b,c,d\ (\vec ab = \vec cd \imp (a \apart b \iff c \apart
d))$.

\medbreak

(i)

Consider any points $a,b,c$.

\ind By theorem~2.7(vi) choose a point $e \apart a,b$.

\ind By theorem~3.24(i) choose the point $f$ such that $\vec ae \congB \vec
cf$,

\ind and then choose the point $d$ such that $\vec eb \congB \vec fd$.

\ind Then $\vec ab = \vec cd$,

\ind so $\exists d\ \vec ab = \vec cd$.

\ind Consider any points $d_1,d_2$ such that $\vec ab = \vec c{d_1},\vec
c{d_2}$.

\iind Suppose $d_1 \apart d_2$.

\iiind Then $d_1 \apart c \OR c \apart d_2$.

\iiind Suppose $d_1 \apart c$.

\iiiind Then by part~(iii) $a \apart b$,

\iiiind so by part~(x) $\vec ab \congB \vec c{d_1},\vec c{d_2}$,

\iiiind so by theorem~3.24(i) $d_1 = d_2$,

\iiiind contrary to hypothesis.

\iiind This refutes $d_1 \apart c$.

\iiind Similarly we refute $c \apart d_2$.

\iiind This is a contradiction.

\iind This refutes $d_1 \apart d_2$.

\iind Hence $d_1 = d_2$.

\ind This shows that $\exists^{\le1} d\ \vec ab = \vec cd$.

\ind Hence $\exists!d\ \vec ab = \vec cd$.

This shows that $\forall a,b,c\ \exists!d\ \vec ab = \vec cd$.

\medbreak

(ii) follows immediately from theorem~3.24(ii).

\medbreak

(iv)

Consider any points $a,b,c,d$ such that $\vec ab = \vec cd$.

\ind Then by part~(vii) $\vec cd = \vec ab$.

\ind Suppose $a \apart c$.

\iind Then $a \apart b \OR b \apart d \OR d \apart c$.

\iind Suppose $a \apart b$.

\iiind Then by part~(x) $\vec ab \congB \vec cd$,

\iiind so by theorem~3.24(iii) $b \apart d$.

\iind This shows that $a \apart b \imp b \apart d$.

\iind Similarly $d \apart c \imp b \apart d$.

\iind Thus in all three cases $b \apart d$.

\ind This shows that $a \apart c \imp b \apart d$.

\ind The converse is similar.

This shows that $\forall a,b,c,d\ (\vec ab = \vec cd \imp (a \apart c \iff b
\apart d))$.

\medbreak

(v)

Consider any points $a,b$.

\ind By theorem~2.7(vi) choose a point $c \apart a$.

\ind By theorem~3.24(i) choose the point $d$ such that $\vec ac \congB \vec
bd$.

\ind By theorem~3.24(ii) $\vec ca \congB \vec db$.

\ind Thus $\vec aa = \vec bb$.

This shows that $\forall a,b\ \vec aa = \vec bb$.

\medbreak

(vi)

Consider any points $a,b$.

\ind By theorem~2.7(vi) choose a point $c \apart a,b$.

\ind By theorem~3.24(iv) $\vec ac \congB \vec ac$ and $\vec cb \congB \vec
cb$,

\ind so $\vec ab = \vec ab$.

This shows that $\forall a,b\ \vec ab = \vec ab$.

\medbreak

(viii)

Consider any points $a,b,c,d,e,f$ such that $\vec ab = \vec cd$ and $\vec cd =
\vec ef$.

\ind Choose points $g_1,g_2,h_2,h_3$ such that $\vec a{g_1} \congB \vec
c{g_2}$ and $\vec{g_1}b \congB \vec{g_2}d$ and $\vec c{h_2} \congB \vec e{h_3}$
and $\vec{h_2}d \congB \vec{h_3}f$.

\ind By theorem~2.7(vi) choose a point $i_2 \apart c,d,g_2,h_2$.

\ind By theorem~3.24(i) choose the point $i_1$ such that $\vec a{i_1} \congB
\vec c{i_2}$

\ind and choose the point $i_3$ such that $\vec c{i_2} \congB \vec e{i_3}$.

\ind By theorem~3.24(vi) $\vec a{i_1} \congB \vec e{i_3}$.

\ind By theorem~3.24(ii) $\vec{i_1}a \congB \vec{i_2}c$,

\ind so since $\vec a{g_1} \congB \vec c{g_2}$ and $i_2 \apart g_2$
theorem~3.24(v,ix) give $\vec{i_1}{g_1} \congB \vec{i_2}{g_2}$,

\ind so since $\vec{g_1}b \congB \vec{g_2}d$ and $i_2 \apart d$
theorem~3.24(v,ix) give $\vec{i_1}b \congB \vec{i_2}d$.

\ind By theorem~3.24(ii) $\vec{i_2}c \congB \vec{i_3}e$,

\ind so since $\vec c{h_2} \congB \vec e{h_3}$ and $i_2 \apart h_2$
theorem~3.24(ix) gives $\vec{i_2}{h_2} \congB \vec{i_3}{h_3}$,

\ind so since $\vec{h_2}d \congB \vec{h_3}f$ and $i_2 \apart d$
theorem~3.24(ix) gives $\vec{i_2}d \congB \vec{i_3}f$.

\ind Since $\vec{i_1}b \congB \vec{i_2}d \congB \vec{i_3}f$ theorem~3.24(vi)
gives $\vec{i_1}b \congB \vec{i_3}f$.

\ind Since $\vec a{i_1} \congB \vec e{i_3}$ and $\vec{i_1}b \congB \vec{i_3}f$
this gives $\vec ab = \vec ef$.

This shows that $\forall a,b,c,d,e,f\ (\vec ab = \vec cd \and \vec cd = \vec ef
\imp \vec ab = \vec ef)$.

\medbreak

(ix)

Consider any points $a,b,c,a',b',c'$ such that $\vec ab = \vec{a'}{b'}$ and
$\vec bc = \vec{b'}{c'}$.

\ind Choose points $d,d'$ such that $\vec ad \congB \vec{a'}{d'}$ and
$\vec db \congB \vec{d'}{b'}$.

\ind Choose points $e,e'$ such that $\vec be \congB \vec{b'}{e'}$ and
$\vec ec \congB \vec{e'}{c'}$.

\ind By theorem~2.7(vi) choose a point $f \apart a,b,c,d,e$.

\ind By theorem~3.24(i) choose the point $f'$ such that $\vec bf \congB
\vec{b'}{f'}$.

\ind By theorem~3.24(ix) $\vec df \congB \vec{d'}{f'}$,

\ind so by theorem~3.24(ix) again $\vec af \congB \vec{a'}{f'}$.

\ind Similarly (with the help of theorem~3.24(ii)) $\vec cf \congB
\vec{c'}{f'}$, so $\vec fc \congB \vec{f'}{c'}$.

\ind Thus $\vec ac = \vec{a'}{c'}$.

This shows that $\forall a,b,c,a',b',c'\ (\vec ab = \vec{a'}{b'} \and \vec bc =
\vec{b'}{c'} \imp \vec ac = \vec{a'}{c'})$.

\medbreak

(xi)

Consider any points $a,b,c,a',b',c'$ such that $\vec ab = \vec{a'}{b'}$ and
$\vec ac = \vec{a'}{c'}$ and $a,b,c$ are contralinear.

\ind Since $a \apart b, c$ part~(x) gives $\vec ab \congB \vec{a'}{b'}$ and
$\vec ac \congB \vec{a'}{c'}$,

\ind so by theorem~3.24(x) $a',b',c'$ are contralinear.

This shows that $\forall a,b,c,a',b',c'\ (\vec ab = \vec{a'}{b'} \and \vec ac =
\vec{a'}{c'} \and a,b,c \cl \imp \newline a',b',c' \cl)$.

The converse follows from this using part~(vii).

\medbreak

(xii)

Consider any points $a,b,c,d,a',b',c',d'$ such that $\vec ab = \vec{a'}{b'}$ and
$\vec ac = \vec{a'}{c'}$ and $\vec ad = \vec{a'}{d'}$ and $a,b,c,d$ are
contraplanar.

\ind Since $a \apart b,c,d$ part~(x) gives $\vec ab \congB \vec{a'}{b'}$ and
$\vec ac \congB \vec{a'}{c'}$ and $\vec ad \congB \vec{a'}{d'}$,

\ind so by theorem~3.24(xi) $a',b',c',d'$ are contraplanar.

This shows that $\forall a,b,c,d,a',b',c',d'\ (\vec ab = \vec{a'}{b'} \and \vec
ac = \vec{a'}{c'} \and \vec ad = \vec{a'}{d'} \and a,b,c,d \cp \imp a',b',c',d'
\cp)$.

The converse follows from this using part~(vii).

\medbreak

(xiii)

Consider any line $l$ and any points $a,b,c,d$ such that $\vec ab = \vec cd$ and
$a,b,c \in l$.

\ind Suppose $a = b$.

\iind Then by part~(iii) $c = d$,

\iind so $d \in l$.

\ind This shows that $a = b \imp d \in l$.

\ind Suppose $a \apart b$.

\iind Then by part~(x) $\vec ab \congB \vec cd$,

\iind so by theorem~3.24(xii) $d \in l$.

\ind This shows that $a \apart b \imp d \in l$.

\ind Hence by theorem~0.1 $d \in l$.

This shows that $\forall l\ \forall a,b,c,d\ (\vec ab = \vec cd \and a,b,c \in l
\imp d \in l)$.

\medbreak

(xiv)

Consider any plane $P$ and any points $a,b,c,d$ such that $\vec ab = \vec cd$
and $a,b,c \in P$.

\ind Suppose $a=b$.

\iind Then by part~(iii) $c=d$,

\iind so $d \in P$.

\ind This shows that $a=b \imp d \in P$.

\ind Suppose $a \apart b$.

\iind Then by part~(x) $\vec ab \congB \vec cd$,

\iind so by theorem~3.24(xiii) $d \in P$.

\ind This shows that $a \apart b \imp d \in P$.

\ind Hence by theorem~0.1 $d \in P$.

This shows that $\forall P\ \forall a,b,c,d\ (\vec ab = \vec cd \and a,b,c \in P
\imp d \in P)$.

\medbreak

(xv)

First we prove the statement under the stronger hypothesis $\vec ab =_1 \vec
cd$.

Consider any lines $l,m$ and any points $a,b,c,d$ such that $\vec ab =_1 \vec
cd$ and $a,b \in l$ and $c \in m$ and $l \preparallel m$.

\ind Then $a,d \apart b,c$, so $ab = l \preparallel m$.

\ind Also $ab \parallel cd$, so by theorem~3.4(iv) $ab \preparallel cd$.

\ind Hence since $c \in m,cd$ theorem~3.8(i) gives $m = cd$,

\ind so $d \in m$.

This shows that $\forall l,m\ \forall a,b,c,d\ (\vec ab =_1 \vec cd \and a,b \in
l \and c \in m \and l \preparallel m \imp d \in m)$.~(1)

Next we prove the statement under the hypothesis $\vec ab =_2 \vec cd$.

Consider any lines $l,m$ and any points $a,b,c,d$ such that $\vec ab =_2 \vec
cd$ and $a,b \in l$ and $c \in m$ and $l \preparallel m$.

\ind Choose points $e,f$ such that $\vec ab =_1 \vec ef$ and $\vec ef =_1 \vec
cd$.

\ind By theorem~3.8(i) choose the line $n$ such that $e \in n$ and $l
\preparallel n$.

\ind Then $m \preparallel n$,

\ind and by (1) $f \in n$, so $d \in m$.

This shows that $\forall l,m\ \forall a,b,c,d\ (\vec ab =_2 \vec cd \and a,b \in
l \and c \in m \and l \preparallel m \imp d \in m)$.~(2)

Finally we prove the full version of the statement.

Consider any lines $l,m$ and any points $a,b,c,d$ such that $\vec ab = \vec cd$
and $a,b \in l$ and $c \in m$ and $l \preparallel m$.

\ind Suppose $a = b$.

\iind Then by part~(iii) $c = d$,

\iind so $d \in m$.

\ind This shows that $a = b \imp d \in m$.

\ind Suppose $a \apart b$.

\iind Then by part~(x) $\vec ab =_2 \vec cd$,

\iind so by (2) $d \in m$.

\ind This shows that $a \apart b \imp d \in m$.

\ind Hence by theorem~0.1 $d \in m$.

This shows that $\forall l,m\ \forall a,b,c,d\ (\vec ab = \vec cd \and a,b \in l
\and c \in m \and l \preparallel m \imp d \in m)$.

\medbreak

(xvi)

First we prove the statement under the stronger hypothesis $\vec ab =_1 \vec
cd$.

Consider any planes $P,Q$ and any points $a,b,c,d$ such that $\vec ab =_1 \vec
cd$ and $a,b \in P$ and $c \in Q$ and $P \preparallel Q$.

\ind Then $a,d \apart b,c$, so $ab \liesin P \preparallel Q$,

\ind so by theorem~3.6(vii) $ab \preparallel Q$.

\ind Also $ab \parallel cd$, so by theorem~3.4(iv) $ab \preparallel cd$.

\ind Hence by theorem~3.6(vi) $Q \preparallel cd$,

\ind so since $c \in Q,cd$ theorem~3.6(ix) gives $cd \liesin Q$,

\ind so $d \in Q$.

This shows that $\forall P,Q\ \forall a,b,c,d\ (\vec ab =_1 \vec cd \and a,b \in
P \and c \in Q \and P \preparallel Q \imp d \in Q)$.~(1)

Next we prove the statement under the hypothesis $\vec ab =_2 \vec cd$.

Consider any planes $P,Q$ and any points $a,b,c,d$ such that $\vec ab =_2 \vec
cd$ and $a,b \in P$ and $c \in Q$ and $P \preparallel Q$.

\ind Choose points $e,f$ such that $\vec ab =_1 \vec ef$ and $\vec ef =_1 \vec
cd$.

\ind By theorem~3.8(ii) choose the plane $R$ such that $e \in R$ and $P
\preparallel R$.

\ind Then $Q \preparallel R$,

\ind and by (1) $f \in R$, so $d \in Q$.

This shows that $\forall P,Q\ \forall a,b,c,d\ (\vec ab =_2 \vec cd \and a,b \in
P \and c \in Q \and P \preparallel Q \imp d \in Q)$.~(2)

Finally we prove the full version of the statement.

Consider any planes $P,Q$ and any points $a,b,c,d$ such that $\vec ab = \vec cd$
and $a,b \in P$ and $c \in Q$ and $P \preparallel Q$.

\ind Suppose $a = b$.

\iind Then by part~(iii) $c = d$,

\iind so $d \in Q$.

\ind This shows that $a = b \imp d \in Q$.

\ind Suppose $a \apart b$.

\iind Then by part~(x) $\vec ab =_2 \vec cd$,

\iind so by (2) $d \in Q$.

\ind This shows that $a \apart b \imp d \in Q$.

\ind Hence by theorem~0.1 $d \in Q$.

This shows that $\forall P,Q\ \forall a,b,c,d\ (\vec ab = \vec cd \and a,b \in P
\and c \in Q \and P \preparallel Q \imp d \in Q)$.

\medbreak

(xvii)

Consider any points $a,a',b,b',c,c'$ such that $\vec ab = \vec{a'}{b'}$ and
$\vec ac = \vec{a'}{c'}$ and $\B(a,b,c)$.

\ind Then $a \apart b,c$,

\ind so by part~(x) $\vec ab \congB \vec{a'}{b'}$ and $\vec ac \congB
\vec{a'}{c'}$,

\ind so by theorem~3.24(xvi) $\B(a',b',c')$.

This shows that $\forall a,a',b,b',c,c'\ (\vec ab = \vec{a'}{b'} \and \vec ac =
\vec{a'}{c'} \and \B(a,b,c) \imp \B(a',b',c'))$.

\medbreak

(xviii)

Consider any planes $P,Q$, any lines $l,m$, and any points $a,b,c,d$, such that
$l \liesout P$ and $l \preparallel m$ and $P \preparallel Q$ and $a \in l,P$ and
$b \in m,P$ and $c \in l,Q$ and $d \in m,Q$.

\ind Since $P \preparallel Q$ choose a plane $R$ such that $P,Q \parallel R$.

\ind Now $P \meets_a l$,

\ind so by theorem~3.5(vi) $Q \meets l$, and by theorem~3.1(v) $R \meets
l$.

\ind and by theorem~3.4(viii) $P,Q,R \meets m$.

\ind Hence choose the points $e,f$ such that $R \meets_e l$ and $R \meets_f m$.

\ind Since $l \preparallel m$ choose a line $n$ such that $l,m \parallel n$.

\ind Then by theorem~3.1(iv) $P,Q,R \meets n$,

\ind so choose the points $g,h,i$ such that $P \meets_g n$ and $Q \meets_h n$
and $R \meets_i n$.

\ind Applying theorem~3.23(xii) to $P,R,l,n$ gives $\vec ag \congA \vec ei$.

\ind Applying theorem~3.23(xii) to $Q,R,l,n$ gives $\vec ch \congA \vec ei$.

\ind Hence $\vec ag \congB \vec ch$.

\ind Applying theorem~3.23(xii) to $P,R,m,n$ gives $\vec bg \congA \vec fi$,

\ind and applying theorem~3.23(xii) to $Q,R,m,n$ gives $\vec dh \congA \vec fi$.

\ind Hence $\vec bg \congB \vec dh$,

\ind so by theorem~3.24(ii) $\vec gb \congB \vec hd$.

\ind This gives $\vec ab = \vec cd$.

This shows that $\forall P,Q\ \forall l,m\ \forall a,b,c,d\ (l \liesout P \and l
\preparallel m \and P \preparallel Q \and a \in l,P \and b \in m,P \and {c \in
l,Q} \and {d \in m,Q} \imp \vec ab = \vec cd)$.

\medbreak

(xix)

Consider any lines $l,m,l',m'$ and any points $a,b,c,d$, such that $l \apart l'$
and $l \preparallel m$ and $l' \preparallel m'$ and $a \in l,l'$ and $b \in
m,l'$ and ${c \in l,m'}$ and ${d \in m,m'}$.

\ind Then $l \meets_a l'$,

\ind so by theorem~1.19(iv) choose the plane $R$ such that $l,l' \liesin R$.

\ind Then $a,b,c \in R$,

\ind so by theorem~3.4(xi) $m,m' \liesin R$,

\ind so $d \in R$.

\ind By theorem~1.19(ii) choose a plane $P$ such that $R \meets_{l'} P$.

\ind Since $l \apart l'$ choose a point $e \in l$ such that $e \out l'$.

\ind Then $e \in l \liesin R$, so $e \out P$,

\ind so $l \liesout P$.

\ind Since $l' \liesin P$ and $l' \preparallel m'$ theorem~3.6(viii) gives
$P \preparallel m'$,

\ind so by theorem~3.8(iii) choose the plane $Q$ such that $m' \liesin Q$ and
$P \preparallel Q$,

\ind Thus $a,b \in l' \liesin P$ and $c,d \in m' \liesin Q$,

\ind so by part~(xviii) $\vec ab = \vec cd$.

This shows that $\forall l,m,l',m'\ \forall a,b,c,d\ (l \apart l' \and l
\preparallel m \and l' \preparallel m' \and a \in l,l' \and b \in m,l' \and {c
\in l,m'} \and {d \in m,m'} \imp \vec ab = \vec cd)$. \qed }

\defn Define a binary relation $\apart$ on vectors by the four equivalent
conditions
$$\eqalignno{
\hskip-10pt \vec ab \apart \vec cd
&\iff \exists e\ (\vec ab = \vec ce \and e \apart d) &\text{(a)} \cr
&\iff \forall e\ (\vec ab = \vec ce \imp e \apart d) &\text{(b)} \cr
&\iff \exists f\ (\vec af = \vec cd \and f \apart b) &\text{(c)} \cr
&\iff \forall f\ (\vec af = \vec cd \imp f \apart b) &\text{(d)}
}$$

\defn The \i{zero vector} $\0$ is defined as $\vec aa$, for an arbitrary
point $a$. (In view of theorem~3.25(v) the choice of $a$ does not matter, up to
$=$.) A vector is \i{positive} iff it is apart from $\0$.

\theorem 3.26.

\item{(i)} The four conditions for $\apart$ are equivalent.

\item{(ii)} Vectors, with equality and apartness relations $=$ and $\apart$,
form a sharp set.

\item{(iii)} $\forall a,b,c\ (\vec ab \apart \vec ac \iff b \apart c)$

\item{(iv)} $\forall a,b\ (\vec ab \apart \vec ba \iff a \apart b)$

\item{(v)} $\forall a,b,c,d\ (\vec ab \apart \vec cd \imp \vec ba \apart
\vec dc)$

\item{(vi)} $\forall a,b,c,d\ (\vec ab \apart \vec cd \imp a \apart c \OR b
\apart d)$

\item{(vii)} $\forall a,b,c,d,d'\ (\vec ab \apart \vec cd \imp
\vec ab \apart \vec c{d'} \OR d' \apart d)$

\item{(viii)} $\forall a,b,c,c',d,\ (\vec ab \apart \vec cd \imp
\vec ab \apart \vec{c'}d \OR c' \apart c)$

\item{(ix)} $\forall a,b\ (\vec ab \apart \0 \iff a \apart b)$.

\indentedlayout{

\proof

(i)

Consider any points $a,b,c,d$.

\ind Conditions~(a) and (b) are equivalent since there is a unique point $e$
such that $\vec ab = \vec ce$.

\ind Conditions~(c) and (d) are equivalent since there is a unique point $f$
such that $\vec af = \vec cd$.

\ind Assume condition~(a), i.e., $\exists e\ (\vec ab = \vec ce \and e \apart
d)$.

\iind Choose such a point $e$.

\iind By theorem~3.25(i) choose the point $f$ such that $\vec af = \vec
cd$.

\iind By theorem~3.25(ii,ix) $\vec bf = \vec ed$,

\iind so by theorem~3.25(iii) $f \apart b$.

\iind Thus $\exists f\ (\vec af = \vec cd \and f \apart b)$, i.e.,
condition~(c).

\ind This shows that condition~(a) implies condition~(c).

\ind The converse is similar.

This shows that the four conditions are equivalent.

\medbreak

(ii)

There are four conditions to check for a sharp set.

\under{$\forall\u\ \u = \u$.} This is theorem~3.25(vi).

\under{$\forall\u,\v\ (\u \apart \v \imp \v \apart \u)$.} This is immediate
from the definition.

\under{$\forall\u,\v,\w\ (\u \apart \w \imp \u \apart \v \OR \v \apart
\w)$}

Consider any vectors $\u\equiv\vec ab$, $\v\equiv\vec cd$, $\w\equiv\vec ef$
such that $\u \apart \w$.

\ind Choose the points $g,h,i$ such that $\u = \vec cg, \vec eh$ and $\w = \vec
ci$.

\ind Since $\u \apart \w$ we have $h \apart f$.

\ind Since $\vec eh = \vec cg$ and $\vec ef = \vec ci$ theorem~3.25(ii,ix)
give $\vec hf = \vec gi$,

\ind so by theorem~3.25(iii) $g \apart i$,

\ind so $g \apart d \OR d \apart i$,

\ind so $\u \apart \v \OR \v \apart \w$, respectively.

This shows that $\forall\u,\v,\w\ (\u \apart \w \imp \u \apart \v \OR \v \apart
\w)$.

\under{$\forall\u,\v\ (\u = \v \iff \NOT\, \u \apart \v)$}

Consider any vectors $\u\equiv\vec ab$ and $\v\equiv\vec cd$.

\ind If $\u = \v$ and $\u \apart \v$ then since $\vec ab = \vec cd$ we have $d
\apart d$ -- a contradiction.

\ind Thus $\u = \v \imp \NOT\, \u \apart \v$.

\ind Suppose $\NOT\, \u \apart \v$.

\iind Choose the point $e$ such that $\u = \vec ce$.

\iind Then $\NOT\, e \apart d$,

\iind i.e., $e = d$,

\iind so $\u = \vec cd \equiv \v$.

\ind This shows that $\NOT\, \u \apart \v \imp \u = \v$.

This shows that $\forall\u,\v\ (\u = \v \iff \NOT\, \u \apart \v)$.

Thus the conditions for a sharp set are verified.

\medbreak

(iii)

Consider any points $a,b,c$.

\ind Since $\vec ab = \vec ab$ it follows from the definition of $\apart$
that $\vec ab \apart \vec ac \iff b \apart c$.

This shows that $\forall a,b,c\ (\vec ab \apart \vec ac \iff b \apart c)$.

\medbreak

(iv)

Consider any points $a,b$.

\ind Suppose $\vec ab \apart \vec ba$.

\iind Choose a point $c$ such that $\vec ab = \vec bc$ and $c \apart a$.

\iind Then $c \apart b \OR b \apart a$.

\iind If $c \apart b$ then theorem~3.25(iii) gives $a \apart b$.

\iind Thus in both cases $a \apart b$.

\ind This shows that $\vec ab \apart \vec ba \imp a \apart b$.

\ind Suppose $a \apart b$.

\iind Choose the point $c$ such that $\vec ab = \vec bc$.

\iind Then by theorem~3.25(x) $\vec ab \congB \vec bc$,

\iind so by theorem~3.24(xvi) $\B(a,b,c)$,

\iind so $a \apart c$,

\iind so $\vec ab \apart \vec ba$.

\ind This shows that $a \apart b \imp \vec ab \apart \vec ba$.

This shows that $\forall a,b\ (\vec ab \apart \vec ba \iff a \apart b)$.

\medbreak

(v)

Consider any points $a,b,c,d$ such that $\vec ab \apart \vec cd$.

\ind Choose a point $e$ such that $\vec ab = \vec ce$ and $e \apart d$.

\ind Choose the point $f$ such that $\vec ba = \vec df$.

\ind Then by theorem~3.25(ii,vii) $\vec ec = \vec ba = \vec df$,

\ind so by theorem~3.25(iv) $c \apart f$,

\ind so $\vec ba \apart \vec dc$.

This shows that $\forall a,b,c,d\ (\vec ab \apart \vec cd \imp \vec ba \apart
\vec dc)$.

\medbreak

(vi)

Consider any points $a,b,c,d$ such that $\vec ab \apart \vec cd$.

\ind Choose a point $e$ such that $\vec ab = \vec ce$ and $e \apart d$.

\ind Then $e \apart b \OR b \apart d$.

\ind If $e \apart b$ then by theorem~3.25(iv) $a \apart c$.

\ind Hence $a \apart c \OR b \apart d$.

This shows that $\forall a,b,c,d\ (\vec ab \apart \vec cd \imp a \apart c \OR b
\apart d)$.

\medbreak

(vii)

Consider any points $a,b,c,d,d'$ such that $\vec ab \apart \vec cd$.

\ind Choose a point $e$ such that $\vec ab = \vec ce$ and $e \apart d$.

\ind Then $e \apart d' \OR d' \apart d$,

\ind so $\vec ab \apart \vec c{d'} \OR d' \apart d$.

This shows that $\forall a,b,c,d,d'\ (\vec ab \apart \vec cd \imp \vec ab \apart
\vec c{d'} \OR d' \apart d)$.

\medbreak

(viii) follows from part~(vii) using part~(v).

\medbreak

(ix) is a special case of part~(iii). \qed }

\defn The \i{sum} of two vectors, $\vec ab$ and $\vec cd$, is defined by
$$ \vec ab + \vec cd \equiv \vec ae $$
where $e$ is the point, given by theorem~3.25(i), such that $\vec cd = \vec be$.

\theorem 3.27.

\item{(i)} $\forall a,b,c\ \vec ab + \vec bc \equiv \vec ac$

\item{(ii)} $\forall \u,\u',\v,\v'\ (\u = \u' \and \v = \v' \imp \u + \v =
\u' + \v')$

\item{(iii)} $\forall\u,\v\ \u + \v = \v + \u$

\item{(iv)} $\forall\u,\v,\w\ (\u + \v) + \w \equiv \u + (\v + \w)$

\item{(v)} $\forall\v\ \v + \0 \equiv \v$

\item{(vi)} $\forall\u,\v,\v'\ (\u + \v \apart \u + \v' \iff \v \apart \v')$

\item{(vii)} $\forall\u,\u',\v,\v'\ (\u+\v \apart \u'+\v' \imp \u \apart \u'
\OR \v \apart \v')$

\item{(viii)} $\forall a,b,c,d\ (\vec ab = \vec cd \imp \vec ac = \vec bd)$.

\item{(ix)} $\forall l\ \forall a,b,c,d,e,f\ (\vec ab + \vec cd =
\vec ef \and a,b,c,d,e \in l \imp f \in l)$

\item{(x)} $\forall P\ \forall a,b,c,d,e,f\ (\vec ab + \vec cd =
\vec ef \and a,b,c,d,e \in P \imp f \in P)$

\indentedlayout{

\proof

(i)

Consider any points $a,b,c$.

\ind By theorem~3.25(vi) $\vec bc = \vec bc$,

\ind so by definition $\vec ab + \vec bc \equiv \vec ac$.

This shows that $\forall a,b,c\ \vec ab + \vec bc \equiv \vec ac$.

\medbreak

(ii)

Consider any vectors $\u \equiv \vec ab$, $\u' \equiv \vec{a'}{b'}$, $\v$ and
$\v'$ such that $\u = \u'$ and $\v = \v'$.

\ind Choose the points $e,e'$ such that $\v = \vec be$ and $\v' = \vec{b'}{e'}$.

\ind By theorem~3.25(vii,viii) $\vec be = \vec{b'}{e'}$,

\ind so by theorem~3.25(ix) $\vec ae = \vec{a'}{e'}$,

\ind i.e., $\vec ab + \v = \vec{a'}{b'} + \v'$.

This shows that $\forall \u,\u',\v,\v'\ (\u = \u' \and \v = \v' \imp \u + \v =
\u' + \v')$.

\medbreak

(iii) is deferred until after (iv).

\medbreak

(iv)

Consider any vectors $\u \equiv \vec ab$, $\v \equiv \vec cd$ and $\w \equiv
\vec ef$.

\ind Choose the point $g$ such that $\vec cd = \vec bg$,

\ind and then choose the point $h$ such that $\vec ef = \vec gh$.

\ind Then $\vec ab + \vec cd \equiv \vec ag$

\ind and $(\vec ab + \vec cd) + \vec ef \equiv \vec ah$.

\ind Choose the point $i$ such that $\vec ef = \vec di$.

\ind Then $\vec cd + \vec ef \equiv \vec ci$.

\ind Since $\vec cd = \vec bg$ and $\vec di = \vec ef =
\vec gh$, theorem~3.25(ix) gives $\vec ci = \vec bh$,

\ind so $\vec ab + (\vec cd + \vec ef) \equiv \vec ah$.

\ind Thus $(\vec ab + \vec cd) + \vec ef \equiv \vec ab + (\vec cd + \vec ef)$.

This shows that $\forall\u,\v,\w\ (\u + \v) + \w \equiv \u + (\v + \w)$.

\medbreak

(iii)

First we prove a special case.

Consider any contralinear points $a,b,c$.

\ind By theorem~3.23(i) choose the point $d$ such that $\vec ba \congA \vec
cd$.

\ind Then by theorem~3.23(ii) $\vec ab \congA \vec dc$.

\ind By theorem~3.23(iii) $\vec bc \congA \vec ad$,

\ind so by theorem~3.24(x) and theorem~3.25(x) $\vec ab = \vec dc$
and $\vec bc = \vec ad$.

\ind Then by parts~(i,ii) $\vec ab + \vec bc \equiv \vec ac
\equiv \vec ad + \vec dc = \vec bc + \vec ab$.

This shows that $\forall^\text{cl} a,b,c\ \vec ab + \vec bc = \vec bc + \vec
ab$.~(1)

Next we prove the same result with weaker conditions.

Consider any points $a,b,c,d$ such that $a \apart b$.

\ind By theorem~3.8(i) choose the line $l$ such that $c \in l$ and $ab
\preparallel l$,

\ind and the line $m$ such that $d \in m$ and $ab \preparallel m$.

\ind By theorem~2.10(ii) choose a point $e \out l,m$.

\ind Then $e \apart c,d$,

\ind so by theorem~3.24(i) choose the point $c'$ such that $\vec ce \congB \vec
b{c'}$,

\ind and the point $d'$ such that $\vec ed \congB \vec b{d'}$.

\ind Since $e \out l$ we have $l \meets_c ce$.

\ind Using theorem~3.24(vii), $b \apart c'$ and $ab \preparallel l \meets ce
\preparallel b{c'}$,

\ind so by theorem~3.4(x) $ab \apart b{c'}$,

\ind so $a,b,c'$ are contralinear.

\ind Similarly since $e \out m$ we have $m \meets_d ed$.

\ind Using theorem~3.24(vii), $b \apart d'$ and $ab \preparallel m \meets ed
\preparallel bd'$,

\ind so by theorem~3.4(x) $ab \apart bd'$,

\ind so $a,b,d'$ are contralinear.

\ind By theorem~3.25(x) $\vec ce = \vec b{c'}$ and $\vec ed = \vec
b{d'}$,

\ind so by parts~(i,ii) $\vec cd \equiv \vec ce + \vec ed = \vec b{c'} +
\vec b{d'}$,

\ind so
$$\eqqalign\quad{
\vec ab + \vec cd
&= \vec ab + (\vec b{c'} + \vec b{d'}) &\text{by part~(ii)} \cr
&\equiv (\vec ab + \vec b{c'}) + \vec b{d'} &\text{by part~(iv)} \cr
&= (\vec b{c'} + \vec ab) + \vec b{d'}
&\text{by (1) and (ii), since $a,b,c'$ are contralinear} \cr
&\equiv \vec b{c'} + (\vec ab + \vec b{d'}) &\text{by part~(iv)} \cr
&= \vec b{c'} + (\vec b{d'} + \vec ab)
&\text{by (1) and (ii), since $a,b,d'$ are contralinear} \cr
&\equiv (\vec b{c'} + \vec b{d'}) + \vec ab &\text{by part~(iv)} \cr
&= \vec cd + \vec ab &\text{by part~(ii).} \cr
}$$

This shows that $\forall^\# a,b\ \forall c,d\ \vec ab + \vec bc = \vec bc + \vec
ab$.~(2)

Finally we prove the general case.

Consider any vectors $\u \equiv \vec ab$ and $\v \equiv \vec cd$.

\ind By theorem~2.7(vi) choose a point $e \apart a,b$.

\ind Then
$$\eqqalign\quad{
\vec ab + \vec cd
&\equiv (\vec ae + \vec eb) + \vec cd &\text{by part~(i)} \cr
&\equiv \vec ae + (\vec eb + \vec cd) &\text{by part~(iv)} \cr
&= \vec ae + (\vec cd + \vec eb) &\text{by (2) and part~(ii)} \cr
&\equiv (\vec ae + \vec cd) + \vec eb &\text{by part~(iv)} \cr
&= (\vec cd + \vec ae) + \vec eb &\text{by (2) and part~(ii)} \cr
&\equiv \vec cd + (\vec ae + \vec eb) &\text{by part~(iv)} \cr
&\equiv \vec cd + \vec ab &\text{by part~(i).} \cr
}$$

This shows that $\forall\u,\v\ \u + \v = \v + \u$.

\medbreak

(v)

Consider any vector $\v \equiv \vec ab$.

\ind By theorem~3.25(v) $\0 = \vec bb$,

\ind so by definition $\vec ab + \0 \equiv \vec ab$.

This shows that $\forall\v\ \v + \0 \equiv \v$.

\medbreak

(vi)

Consider any vectors $\u \equiv \vec ab$, $\v$ and $\v'$.

\ind Choose the points $e,e'$ such that $\v = \vec be$ and $\v' = \vec
b{e'}$.

\ind Then $\u + \v \equiv \vec ae$ and $\u + \v' \equiv \vec a{e'}$,

\ind so by theorem~3.26(iii) $\u + \v \apart \u + \v' \iff e \apart e' \iff
\vec be \apart \vec b{e'} \iff \v \apart \v'$.

This shows that $\forall\u,\v,\v'\ (\u + \v \apart \u + \v' \iff \v \apart
\v')$.

\medbreak

(vii)

Consider any vectors $\u,\u',\v,\v'$ such that $\u+\v \apart \u'+\v'$.

\ind Then $\u+\v \apart \u'+\v \OR \u'+\v \apart \u'+\v'$,

\ind so by parts~(iii,vi) $\u \apart \u' \OR \v \apart \v'$.

This shows that $\forall\u,\u',\v,\v'\ (\u+\v \apart \u'+\v' \imp \u \apart \u'
\OR \v \apart \v')$.

\medbreak

(viii)

Consider any points $a,b,c,d$ such that $\vec ab = \vec cd$.

\ind Then
$$\eqqalign\quad{
\vec ac + \vec cd &\equiv \vec ad
\equiv \vec ab + \vec bd &\text{by part~(i)} \cr
&= \vec bd + \vec ab &\text{by part~(iii)} \cr
&= \vec bd + \vec cd, &\text{by part~(ii),}\cr
}$$

\ind so by part~(vi) $\vec ac = \vec bd$.

This shows that $\forall a,b,c,d\ (\vec ab = \vec cd \imp \vec ac = \vec bd)$.

\medbreak

(ix)

Consider any line $l$ and any points $a,b,c,d,e,f$ such that $\vec ab + \vec cd
= \vec ef$ and $a,b,c,d,e \in l$.

\ind Choose the point $g$ such that $\vec cd = \vec bg$.

\ind Then $\vec ag \equiv \vec ab + \vec cd = \vec ef$,

\ind so by theorem~3.25(xiii) $g \in l$ and so $f \in l$.

This shows that $\forall l\ \forall a,b,c,d,e,f\ (\vec ab + \vec cd = \vec ef
\and a,b,c,d,e \in l \imp f \in l)$.

\medbreak

(x)

Consider any plane $P$ and any points $a,b,c,d,e,f$ such that $\vec ab + \vec cd
= \vec ef$ and $a,b,c,d,e \in P$.

\ind Choose the point $g$ such that $\vec cd = \vec bg$.

\ind Then $\vec ag \equiv \vec ab + \vec cd = \vec ef$,

\ind so by theorem~3.25(xiv) $g \in P$ and so $f \in P$.

This shows that $\forall P\ \forall a,b,c,d,e,f\ (\vec ab + \vec cd = \vec ef
\and a,b,c,d,e \in P \imp f \in P)$. \qed }

\local{
\medskip\f
From now on I shall use the most familiar algebraic properties of addition
(theorem~3.27(ii--v) and sometimes (vi)) tacitly. }

\defn For any vector $\vec ab$, define $-\vec ab \equiv \vec ba$.

For any vectors $\u$ and $\v$, define $\u - \v \equiv \u + (-\v)$.

Note that $-\0 \equiv \0$ and $\0-\u=-\u$.

\theorem 3.28.

\item{(i)} $\forall\u,\v\ (\u \apart \v \iff -\u \apart -\v)$

\item{(ii)} $\forall\u\ -(-\u) = \u$

\item{(iii)} $\forall\u\ \u - \u = \0$

\item{(iv)} $\forall\u,\v,\w\ (\u + \w \apart \v \iff \u \apart \v - \w)$

\item{(v)} $\forall\u,\v\ -(\u+\v) = -\u-\v$

\indentedlayout{

\proof

(i)

For any $\u,\v,\w$, theorem~3.27(vi) gives $\u \apart \v \iff -\v \apart -\u
\iff -\u \apart -\v$.

\medbreak

(ii) is immediate.

\medbreak

(iii) follows immediately from theorem~3.27(i).

\medbreak

(iv)

Consider any vectors $\u,\v,\w$.

\ind Then
$$\eqqalign\quad{
\u + \w \apart \v
&\iff \u + \w -\w \apart \v -\w &\text{by theorem~3.27(vi)}\cr
&\iff \u + \0 \apart \v -\w &\text{by part~(iii)}\cr
&\iff \u \apart \v - \w. &\cr
}$$

This shows that $\forall\u,\v,\w\ (\u + \w \apart \v \iff \u \apart \v - \w)$.

\medbreak

(v)

Consider any vectors $\u,\v$.

\ind By part~(iii), $-\u-\v+\u+\v = \u-\u+\v-\v = \0$,

\ind so by part~(iv) $-\u-\v = -(\u+\v)$.

This shows that $\forall\u,\v\ -(\u+\v) = -\u-\v$. \qed }

\defn For any $n:\Z$ and any vector $\v$, define the vector $n \v$ by
$$\eqalign{
0\v &\equiv \0 \cr
\forall n:\Z^{\ge0}\ \ (n+1)\v &\equiv n\v + \v \cr
\forall n:\Z^+\ \ (-n) \v &\equiv n (-\v).
}$$
I shall insert a dot where it aids readability, e.g., $n\cdot\vec ab$.

\theorem 3.29. (The variables $m,n$ range over $\Z$ unless restricted.)

\item{(i)} $\forall n\ \forall\v\ (-n)\v = n(-\v) = -(n\v)$

\item{(ii)} $\forall n\ n\0 = \0$

\item{(iii)} $\forall m,n\ \forall\v\ (m+n)\v = m\v + n\v$

\item{(iv)} $\forall n\ \forall\u,\v\ n(\u + \v) = n\u + n\v$

\item{(v)} $\forall m,n\ \forall\v\ (mn)\v = m(n\v)$

\item{(vi)} $\forall n\ \forall\u,\v\ (n\u \apart n\v \imp \u \apart
\v)$

\item{(vii)} $\forall n:\Z^{\ne0}\ \forall\u,\v\ (\u\apart\v \imp n\u
\apart n\v)$

\item{(viii)} $\forall m,n\ \forall\v\!\apart\!\0\ (m \ne n \imp m\v \apart
n\v)$

\item{(ix)} $\forall n\ \forall l\ \forall a,b,c,d\ (n\cdot\vec ab = \vec cd
\and a,b,c \in l \imp d \in l)$

\item{(x)} $\forall n\ \forall P\ \forall a,b,c,d\ (n\cdot\vec ab = \vec cd
\and a,b,c \in P \imp d \in P)$

\indentedlayout{

\proof

\medbreak

I shall prove part~(vi) before the others.

(vi)

Consider any vectors $\u,\v$.

\ind Define an inductive hypothesis $P_n$, for any $n:\Z^{\ge0}$, as $n\u
\apart n\v \imp \u \apart \v$.

\ind Now $0\u = \0 = 0\v$, so $P_0$ holds vacuously.

\ind Consider any $n:\Z^{\ge0}$ such that $P_n$ holds.

\iind Suppose $(n+1)\u \apart (n+1)\v$.

\iiind This means $n\u + \u \apart n\v + \v$,

\iiind so by theorem~3.27(vii) $n\u \apart n\v \OR \u \apart \v$,

\iiind so by $P_n$ we have $\u \apart \v$.

\iind This shows that $(n+1)\u \apart (n+1)\v \imp \u \apart \v$,
i.e., $P_{n+1}$.

\ind This shows that $\forall n:\Z^{\ge0}\ (P_n \imp P_{n+1})$.

\ind Hence by induction $\forall n:\Z^{\ge0}\ P_n$.

This shows that $\forall\u,\v\ \forall n:\Z^{\ge0}\ P_n$.

Consider any $n:\Z^+$ and any vectors $\u,\v$.

\ind Then, by theorem~3.28(i), $(-n)\u \apart (-n)\v \imp n(-\u)
\apart n(-\v) \imp -\u \apart -\v \imp \u \apart \v$.

This shows that $\forall n:\Z^+\ \forall\u,\v\ ((-n)\u \apart (-n)\v \imp \u
\apart \v)$.

Hence $\forall n\ \forall\u,\v\ (n\u \apart n\v \imp \u \apart \v)$.

\medbreak

(i)

First, for any $n\from\Z^+$ or $n\from\Z^-$, the definition gives $\forall\v\
(-n)\v \equiv n(-\v)$,

and we also have $(-0)\v = \0 = 0(-\v)$,

so $\forall n\ \forall\v\ (-n)\v = n(-\v)$.

Secondly, by induction on $n$, $\forall n:\Z^+\ \forall \v\ (-n)\v + n\v = \0$.

Hence also $\forall n:\Z^-\ \forall \v\ (-n)\v + n\v = \0$.

Also $\forall \v\ (-0)\v + 0\v = \0$.

Hence $\forall n\ \forall \v\ (-n)\v + n\v = \0$,

so by theorem~3.28(iv) $\forall n\ \forall \v\ (-n)\v = 0-n\v = -(n\v)$.

Thus $\forall n\ \forall\v\ (-n)\v = n(-\v) = -(n\v)$.

\medbreak

(ii)

By induction on $n$, $\forall n:\Z^{\ge0}\ n\0 = \0$.

Also $\forall n:\Z^+\ (-n)\0 = n(-\0) \equiv n\0 = \0$.

Thus $\forall n\ n\0 = \0$.

\medbreak

(iii)

Induction on $n$ gives $\forall m,n:\Z^{\ge0}\ \forall v\ (m+n)\v = m\v + n\v$.

Consider any $m,n$ and any vector $v$.

\ind We already have $m,n \ge 0 \imp (m+n)\v = m\v + n\v$.

\ind Suppose $m \ge 0$ and $n < 0$ and $m+n \ge 0$.

\iind Then
$m\v = (m+n)\v + (-n)\v$,

\iind so by part~(i) $m\v + n\v = (m+n)\v$.

\ind This shows that $m \ge 0 \and n < 0 \and m+n \ge 0 \imp (m+n)\v =
m\v + n\v$.

\ind Suppose $m \ge 0$ and $n < 0$ and $m+n < 0$.

\iind Then
$(-n)\v = (-m-n)\v + m\v$,

\iind so by part~(i) $(m+n)\v = m\v + n\v$.

\ind This shows that $m \ge 0 \and n < 0 \and m+n < 0 \imp (m+n)\v =
m\v + n\v$.

\ind Similarly $m < 0 \and n \ge 0 \and m+n \ge 0 \imp (m+n)\v =
m\v + n\v$

\ind and $m < 0 \and n \ge 0 \and m+n < 0 \imp (m+n)\v =
m\v + n\v$.

\ind If $m,n < 0$ then, by part~(i),
$(m+n)\v = (-m-n)(-\v) = (-m)(-\v) + (-n)(-\v) = m\v + n\v$.

\ind Thus in all cases $(m+n)\v = m\v + n\v$.

This shows that $\forall m,n\ \forall v\ (m+n)\v = m\v + n\v$.

\medbreak

(iv)

By induction on $n$, $\forall n:\Z^{\ge0}\ \forall\u,\v\ n(\u + \v) = n\u +
n\v$.

For any $n:\Z^+$ and any vectors $\u,\v$,
$$\eqqalign\quad{
(-n)(\u+\v)
&= n(-(\u+\v)) & \cr
&= n(-\u-\v) &\text{by theorem~3.28(v) and part~(vi)} \cr
&= n(-\u) + n(-\v) &\text{as just proved} \cr
&= (-n)\u + (-n)\v. & \cr
}$$

Thus $\forall n\ \forall\u,\v\ n(\u + \v) = n\u + n\v$.

\medbreak

(v)

By induction on $n$, using parts~(ii,iii,iv,vi), $\forall m\ \forall
n:\Z^{\ge0}\ \forall\v\ (mn)\v = m(n\v)$.

For any $m$, any $n:\Z^+$, and any vector $\v$, using parts~(i,vi), $(m(-n))\v
\equiv (-mn)\v = (mn)(-\v) = m(n(-\v)) = m((-n)\v)$.

Thus $\forall m,n\ \forall\v\ (mn)\v = m(n\v)$.

This proves part~(v).

\medbreak

For (vii) and (viii) we shall need a preliminary result.

Consider any positive vector $\v\equiv\vec ab$.

\ind By theorem~3.26(ix) $a \apart b$.

\ind Define the point $e_n$, for any $n:\Z^+$, by $n\v = \vec a{e_n}$,
using theorem~3.25(i).

\ind Consider any $n:\Z^+$.

\iind Then $\vec a{e_n} + \vec{e_n}{e_{n+1}} \equiv \vec a{e_{n+1}}
= (n+1)\v \equiv n\v + \v = \vec a{e_n} + \v$,

\iind so by theorem~3.27(vi) $\vec{e_n}{e_{n+1}} = \v$,

\iind so by theorem~3.25(x) $\vec{e_n}{e_{n+1}} \congB \v$.

\ind This shows that $\forall n:\Z^+\ \vec{e_n}{e_{n+1}} \congB \v$.

\ind Then $\vec a{e_1} = 1\v \equiv 0\v + \v \equiv \0 + \v = \v
\congB \vec{e_1}{e_2}$,

\ind and by theorem~3.24(vii) $e_1 \apart e_2$,

\ind so by theorem~3.25(x) $\vec a{e_1} \congB \vec{e_1}{e_2}$,

\ind so by theorem~3.24(xv) $\B(a,e_1,e_2)$.

\ind Consider any $n:\Z^+$ such that $\B(a,e_n,e_{n+1})$.

\iind Then $\vec{e_n}{e_{n+1}} \congB \v \congB \vec{e_{n+1}}{e_{n+2}}$,

\iind so by theorem~3.24(xv) $\B(e_n,e_{n+1},e_{n+2})$,

\iind so $\B_4(a,e_n,e_{n+1},e_{n+2})$,

\iind so $\B(a,e_{n+1},e_{n+2})$.

\ind This shows that $\forall n:\Z^+\ (\B(a,e_n,e_{n+1}) \imp
\B(a,e_{n+1},e_{n+2}))$.

\ind Hence by induction $\forall n:\Z^+\ \B(a,e_n,e_{n+1})$.

\ind Hence $\forall n:\Z^+\ a \apart e_n$,

\ind so by theorem~3.26(ix) $\forall n:\Z^+\ n\v = \vec a{e_n} \apart
\0$.

This shows that $\forall\v\ (\v \apart \0 \imp \forall n:\Z^+\ n\v \apart \0)$,

i.e., $\forall n:\Z^+\ \forall\v\ (\v \apart \0 \imp n\v \apart \0)$.

Consider any $n:\Z^+$ and any positive vector $\v$.

\ind Then by theorem~3.28(i) $-\v \apart -\0 \equiv \0$,

\ind so $(-n)\v = n(-\v) \apart \0$.

This shows that $\forall n:\Z^+\ \forall\v\ (\v \apart \0 \imp (-n)\v \apart
\0)$.

Hence $\forall n:\Z^{\ne0}\ \forall\v\ (\v \apart \0 \imp n\v \apart \0)$.~($*$)

\medskip

(vii)

Consider any $n:\Z^{\ne0}$ and any vectors $\u,\v$ such that $\u\apart\v$.

\ind By theorem~3.28(iv) $\u-\v \apart \0$,

\ind so, by $(*)$, $n(\u-\v) \apart \0$,

\ind so, by part~(iv) and theorem~3.27(vi), $n\u = n(\u-\v) +
n\v \apart \0 + n\v = n\v$.

This shows that $\forall n:\Z^{\ne0}\ \forall\u,\v\ (\u\apart\v \imp n\u \apart
n\v)$.

\medbreak

(viii)

Consider any unequal $m,n$ and any positive vector $\v$.

\ind Then, by ($*$), $(m-n)\v \apart \0$,

\ind so by part~(iii) and theorem~3.27(vi) $m\v = (m-n)\v + n\v
\apart \0 + n\v = n\v$.

This shows that $\forall m,n\ \forall\v\!\apart\!\0\ (m \ne n \imp m\v \apart
n\v)$.

\medbreak

(ix)

Consider any line $l$ and any points $a,b,c,d$ such that $a,b,c \in l$ and
$0\cdot\vec ab = \vec cd$.

\ind Then $\0 = 0\cdot\vec ab = \vec cd$,

\ind so by theorem~3.25(iii) $c = d$,

\ind so $d \in l$.

This shows that $\forall l\ \forall a,b,c,d\ (0\cdot\vec ab = \vec cd \and a,b,c
\in l \imp d \in l)$.

By induction from theorem~3.27(ix), $\forall n:\Z^+\ \forall l\ \forall a,b,c,d\
(n\cdot\vec ab = \vec cd \and a,b,c \in l \imp d \in l)$.

Consider any $n:\Z^+$, any line $l$, and any points $a,b,c,d$ such that $a,b,c
\in l$ and $(-n)\cdot\vec ab = \vec cd$.

\ind Then $n\cdot\vec ba = n(-\vec ab) = (-n)\cdot\vec ab = \vec cd$,

\ind which, as just proved, implies $d \in l$.

This shows that $\forall n:\Z^+\ \forall l\ \forall a,b,c,d\ ((-n)\cdot\vec ab =
\vec cd \and a,b,c \in l \imp d \in l)$.

Thus $\forall n\ \forall l\ \forall a,b,c,d\ (n\cdot\vec ab = \vec cd \and a,b,c
\in l \imp d \in l)$.

\medbreak

(x) is proved just like (ix). \qed }

\theorem 3.30.

\item{(i)} $\forall\v\ \exists!\u\ 2\u = \v$

\f
(The vector $\u$ such that $2\u = \v$ is called $\frac12\v$.)

\smallskip

\item{(ii)} $\forall\v,\w\ (\v \apart \frac12\w \iff 2\v \apart \w)$

\item{(iii)} $\forall\v,\w\ \bigl(\frac12\v \apart \frac12\w \iff \v \apart \w
\bigr)$

\item{(iv)} $\forall\v,\w\ \frac12(\v+\w) = \frac12\v + \frac12\w$

\indentedlayout{

\proof

(i)

First we prove existence of $\u$ for the case where $\v\apart\0$.

Consider any vector $\v \equiv \vec ab \apart\0$.

\ind Then $a \apart b$.

\ind By theorem~1.4(iii) choose a point $c \out ab$.

\ind Define the plane $P \equiv abc$.

\ind By theorem~3.25(i) choose the points $d,e$ such that $\vec ac = \vec bd$
and $\vec ca = \vec be$.

\ind Then by theorem~3.25(xiv) $d,e \in P$.

\ind Also $a \apart c$, so by theorem~3.25(iii) $b \apart d,e$,

\ind and by theorem~3.25(x) $\vec ac =_2 \vec bd$ and $\vec ca =_2 \vec be$.

\ind Moreover $b \out ac$, so $ac \apart bd$,

\ind so by theorem~3.24(viii) $\vec ac =_1 \vec bd$,

\ind so $ab \parallel cd$,

\ind so $d \out ab$ and by theorem~2.37(ii) $c \sim_{ab,P} d$.

\ind By theorem~3.24(ii) $\vec db =_2 \vec ca =_2 \vec be$,

\ind so by theorem~3.24(xv) $\B(d,b,e)$,

\ind so by theorem~2.17(viii) $d \simapart_{ab,P} e$.

\ind Thus we have $c \sim_{ab,P} d \simapart_{ab,P} e$,

\ind so choose a point $f \from ab$ such that $\B(c,f,e)$,

\ind and by theorem~3.25(i) choose the point $g$ such that $\vec fb = \vec ag$.

\ind Then by theorem~3.25(xiii) $g \in ab$.

\ind Also $\vec fe \equiv \vec fb + \vec be = \vec be + \vec fb
= \vec be + \vec ag = \vec ca + \vec ag \equiv \vec cg$,

\ind so by theorem~3.27(viii) $\vec fc = \vec eg$,

\ind so since $f \apart e,c$ theorem~3.25(x) gives $\vec fe \congB \vec cg$ and
$\vec fc \congB \vec eg$.

\ind Suppose $g \out ce$.

\iind Then by theorem~3.24(vii) $fe \preparallel cg \meets_g eg \preparallel
fc$,

\iind so by theorem~3.4(x) $fe \apart fc$,

\iind which contradicts $\B(c,f,e)$.

\ind This shows that $g \in ce$.

\ind Since $c \out ab$ we have $ab \apart ce$,

\ind so $ab \meets_f ce$ and $ab \meets_g ce$,

\ind so $f=g$,

\ind so $2\vec af = \vec af + \vec ag = \vec af + \vec fb = \vec ab = \v$.

\ind Thus $\exists\u\ 2\u = \v$.

This shows that $\forall\v\!\apart\!\0\ \exists\u\ 2\u = \v$.

Consider any vector $\v \equiv \vec ab$.

\ind Choose a point $c \apart a,b$.

\ind Then $\vec ca,\vec cb \apart \0$,

\ind so choose vectors $\w,\w'$ such that $2\w = \vec ca$ and $2\w' = \vec cb$.

\ind Then $2(\w'-\w) = 2\w'-2\w = \vec cb - \vec ca = \vec ab \equiv \v$.

\ind Thus $\exists\u\ 2\u = \v$.

\ind Consider any vectors $\u,\u'$ such that $2\u = 2\u' = \v$.

\iind By theorem~3.29(vii) $\u = \u'$,

\ind This shows that $\exists^{\le1}\u\ 2\u = \v$.

\ind Thus $\exists!\u\ 2\u = \v$.

This shows that $\forall\v\ \exists!\u\ 2\u = \v$.

\medbreak

(ii)

Consider any vectors $\v,\w$.

\ind By theorem~3.29(vi,vii) $\v \apart \frac12\w \iff 2\v \apart 2(\frac12\w)
\iff 2\v \apart\w$.

This shows that $\forall\v,\w\ (\v \apart \frac12\w \iff 2\v \apart \w)$.

\medbreak

(iii)

Consider any vectors $\v,\w$.

\ind By theorem~3.29(vi,vii) $\frac12\v \apart \frac12\w \iff 2(\frac12\v)
\apart 2(\frac12\w) \iff \v \apart \w$.

This shows that $\forall\v,\w\ \bigl(\frac12\v \apart \frac12\w \iff \v \apart
\w \bigr)$.

\medbreak

(iv)

Consider any vectors $\v,\w$.

\ind Then by theorem~3.29(iv) $\v + \w = 2(\frac12\v) + 2(\frac12\w) =
2\bigl(\frac12\v + \frac12\w\bigr)$,

\ind so by part~(ii) $\frac12(\v+\w) = \frac12\v + \frac12\w$.

This shows that $\forall\v,\w\ \frac12(\v+\w) = \frac12\v + \frac12\w$. \qed }

\defn Define a binary relation $\isosense$ on vectors by
$$\eqalign{
\u \isosense \v
&\iff \exists a,b,c\ (\u = \vec ab \and \v = \vec ac \and b \sim_a c) \cr
&\iff \forall a,b,c\ (\u = \vec ab \and \v = \vec ac \imp b \sim_a c).
}$$
This is pronounced, \ic{$\u$ points in the same direction as $\v$}.

\theorem 3.31.

\item{(i)} The two conditions for $\isosense$ are equivalent.

\item{(ii)} $\forall\u,\v\ (\u \isosense \v \imp \u,\v \apart \0)$

\item{(iii)} $\isosense$ is an equivalence relation on positive vectors.

\item{(iv)} $\forall a,b,c\ (\B(a,b,c) \iff \vec ab \isosense \vec bc \iff
\vec ab,\vec bc \isosense \vec ac)$

\item{(v)} $\forall\u,\v,\w\ (\u,\v \isosense \w \imp \u+\v \isosense \w)$

\item{(vi)} $\forall\u\ \NOT\ \u \isosense -\u$

\item{(vii)} $\forall\u,\v\ (\u \isosense \v \iff -\u \isosense -\v)$

\item{(viii)} $\forall\v\!\apart\!\0\ \forall n:\Z\ (n\v \isosense \v
\iff n > 0)$

\item{(ix)} $\forall\u\!\apart\!\0\ \exists^\infty \v\ \u \isosense \v$

\item{(x)} $\forall l\ \forall^\# a,b\from l\ \forall c_1,\ldots c_n\from l\
\exists d\from l\ \vec{c_1}d, \ldots \vec{c_n}d \isosense \vec ab$

\item{(xi)} $\forall l\ \forall a,b,c,d\from l\ (\vec ab \isosense \vec cd \iff
\T(a,b,c,d))$

\medskip\f
(Recall the $\T$ relation defined just before theorem~2.27.)

\indentedlayout{

\proof

(i)

Consider any vectors $\u,\v$.

\ind Suppose $\exists a,b,c\ (\u = \vec ab \and \v = \vec ac \and b \sim_a c)$.

\iind Consider any points $a',b',c'$ such that $\u = \vec{a'}{b'}$ and $\v
= \vec{a'}{c'}$.

\iiind Then $\vec ab = \u = \vec{a'}{b'}$ and $\vec ac = \v = \vec{a'}{c'}$.

\iiind Since $b \sim_a c$ choose a point $d$ such that $\B(d,a,b)$ and
$\B(d,a,c)$.

\iiind By theorem~3.25(i) choose the point $d'$ such that $\vec ad =
\vec{a'}{d'}$.

\iiind Then by theorem~3.25(ii) $\vec da = \vec{d'}{a'}$,

\iiind so $\vec db \equiv \vec da + \vec ab = \vec{d'}{a'} + \vec{a'}{b'}
\equiv \vec{d'}{b'}$,

\iiind and $\vec dc \equiv \vec da + \vec ac = \vec{d'}{a'} + \vec{a'}{c'}
\equiv \vec{d'}{c'}$,

\iiind so by theorem~3.25(xvii) $\B(d',a',b')$ and $\B(d',a',c')$,

\iiind so $b' \sim_{a'} c'$.

\iind This shows that $\forall a',b',c'\ (\u = \vec{a'}{b'} \and \v
= \vec{a'}{c'} \imp b' \sim_{a'} c')$.

\ind This shows that the first condition implies the second.

\ind Conversely suppose $\forall a,b,c\ (\u = \vec ab \and \v = \vec ac \imp
b \sim_a c)$.

\iind Choose an arbitrary point $a$.

\iind By theorem~3.25(i) choose the point $b$ such that $\u = \vec ab$ and
the point $c$ such that $\v = \vec ac$.

\iind By hypothesis $b \sim_a c$.

\iind Thus $\exists a,b,c\ (\u = \vec ab \and \v = \vec ac \and b \sim_a c)$.

\ind This shows that the second condition implies the first.

Thus the two conditions for $\isosense$ are equivalent.

\medbreak

(ii)

Consider any vectors $\u,\v$ such that $\u \isosense \v$.

\ind Choose points $a,b,c$ such that $\u = \vec ab$ and $\v = \vec ac$ and $b
\sim_a c$.

\ind Then $a \apart b,c$,

\ind so by theorem~3.26(ix) $\u = \vec ab \apart \0$ and $\v = \vec ac
\apart \0$.

This shows that $\forall\u,\v\ (\u \isosense \v \imp \u,\v \apart \0)$.

\medbreak

(iii)

There are three conditions to check for an equivalence relation.

(a) Reflexivity.

Consider any positive vectors $\u,\v$ such that $\u=\v$.

\ind Thus $\u \equiv \vec ab$, for some points $a,b$, with $a \apart b$ by
theorem~3.26(ix).

\ind Then also $\v = \u \equiv \vec ab$,

\ind and by theorem~2.23(ii) $b \sim_a b$,

\ind so $\u \isosense \v$.

This shows that $\forall\u,\v\!\apart\!\0\ (\u = \v \imp \u \isosense \v)$.

\smallbreak

(b) Symmetry.

It is immediate that $\forall\u,\v\!\apart\!\0\ (\u \isosense \v \imp \v
\isosense \u)$.

\smallbreak

(c) Transitivity.

Consider any positive vectors $\u,\v,\w$ such that $\u \isosense \v$ and $\v
\isosense \w$.

\ind Choose points $a,b,c$ such that $\u = \vec ab$ and $\v = \vec ac$ and $b
\sim_a c$.

\ind By theorem~3.25(i) choose the point $d$ such that $\w = \vec ad$.

\ind Then $c \sim_a d$,

\ind so $b \sim_a c \sim_a d$.

\ind Thus $\u \isosense \w$.

This shows that $\forall\u,\v,\w\!\apart\!\0\ (\u \isosense \v \and \v \isosense
\w \imp \u \isosense \w)$.

\smallbreak

This verifies that $\isosense$ is an equivalence relation on positive vectors.

\medbreak

(iv)

Consider any points $a,b,c$.

\ind Suppose $\vec ab \isosense \vec bc$.

\iind By theorem~3.25(i) choose the point $d$ such that $\vec bc = \vec ad$.

\iind Then $b \sim_a d$,

\iind and by part~(ii) $\vec bc \apart \0$, so by theorem~3.26(ix) $b \apart
c$,

\iind so by theorem~3.25(x) and theorem~3.24(v) $\vec ad \congB \vec bc$.

\iind Hence by theorem~3.24(xiv) $\B(a,b,c)$.

\ind This shows that $\vec ab \isosense \vec bc \imp \B(a,b,c)$.

\ind Conversely suppose $\B(a,b,c)$.

\iind By theorem~3.25(i) choose the point $a^*$ such that $\vec ab = \vec
b{a^*}$.

\iind Then since $a \apart b$ theorem~3.25(x) gives $\vec ab \congB \vec
b{a^*}$,

\iind so by theorem~3.24(xv) $\B(a,b,a^*)$,

\iind so $a^* \sim_b c$,

\iind so $\vec ab = \vec b{a^*} \isosense \vec bc$.

\ind This shows that $\B(a,b,c) \imp \vec ab \isosense \vec bc$.

\ind Part~(iii) gives immediately $\vec ab,\vec bc \isosense \vec ac \imp
\vec ab \isosense \vec bc$.

\ind Suppose $\B(a,b,c)$.

\iind Then $b \sim_a c$,

\iind so $\vec ab \isosense \vec ac$,

\iind and, as shown above, $\vec ab \isosense \vec bc$,

\iind so $\vec bc \isosense \vec ab \isosense \vec ac$.

\ind This shows that $\B(a,b,c) \imp \vec ab,\vec bc \isosense \vec ac$.

This shows that $\forall a,b,c\ (\B(a,b,c) \iff \vec ab \isosense \vec bc \iff
\vec ab,\vec bc \isosense \vec ac)$.

\medbreak

(v)

Consider any vectors $\u,\v,\w$ such that $\u,\v \isosense \w$.

\ind Choose points $a,b,d$ such that $\u = \vec ab$ and $\w = \vec ad$ and $b
\sim_a d$.

\ind By theorem~3.25(i) choose the point $c$ such that $\v = \vec ac$ and
the point $e$ such that $\v = \vec be$.

\ind Then $c \sim_a d \sim_a b$ and $a \apart b,c$,

\ind and $\u+\v = \vec ab + \vec be \equiv \vec ae$.

\ind Now $\vec ac = \v = \vec be$, so by theorem~3.25(x) $\vec ac \congB
\vec be$,

\ind so by theorem~3.24(xiv) $\B(a,b,e)$,

\ind so by theorem~2.23(iii) $e \sim_a b \sim_a d$.

\ind Thus $\u+\v \isosense \w$.

This shows that $\forall\u,\v,\w\ (\u,\v \isosense \w \imp \u+\v \isosense \w)$.

\medbreak

(vi)

Consider any vector $\u$ such that $\u \isosense -\u$.

\ind Choose points $a,b,c$ such that $\u = \vec ab$ and $-\u = \vec ac$ and $b
\sim_a c$.

\ind Then $a \apart b,c$,

\ind and by theorem~3.28(i) $\vec ca = \u = \vec ab$,

\ind so by theorem~3.25(x) $\vec ca \congB \vec ab$,

\ind so by theorem~3.24(xv) $\B(c,a,b)$,

\ind which contradicts $b \sim_a c$.

This shows that $\forall\u\ \NOT\ \u \isosense -\u$.

\medbreak

(vii)

Consider any vectors $\u,\v$.

\ind Suppose $\u \isosense \v$.

\iind Choose points $a,b,c$ such that $\u = \vec ab$ and $\v = \vec ac$ and $b
\sim_a c$.

\iind By theorem~3.25(i) choose the point $d$ such that $-\u = \vec cd$.

\iind Now $a \apart b,c$ and by theorem~3.28(i) $\vec ab = \u = \vec dc$,

\iind so by theorem~3.25(x) $\vec ab \congB \vec dc$,

\iind so by theorem~3.24(vii) $d \apart c$ and $ab \preparallel dc$,

\iind but $c \in ab,dc$, so by theorem~3.8(i) $ab = dc$,

\iind i.e., $d \in ab$.

\iind Thus $a \sim_{c,ab} d \OR a \simapart_{c,ab} d$,

\iind i.e., $a \sim_c d \OR \B(a,c,d)$.

\iind Suppose $\B(a,c,d)$.

\iiind Then by part~(iv) $\u \isosense \v = \vec ac \isosense \vec cd
= -\u$,

\iiind contradicting part~(vi).

\iind Thus rules out $\B(a,c,d)$.

\iind Thus $a \sim_c d$,

\iind so $-\u = \vec cd \isosense \vec ca = -\v$.

\ind This shows that $\u \isosense \v \imp -\u \isosense -\v$.

\ind The converse is similar.

This shows that $\forall\u,\v\ (\u \isosense \v \iff -\u \isosense -\v)$.

\medbreak

(viii)

Consider any positive vector $\v$.

\ind By induction from part~(v), $\forall n:\Z^+\ n\v \isosense \v$.

\ind Now $0\v = \0$, so by part~(ii) $\NOT\, 0\v \isosense \v$.

\ind Consider any positive integer $n$.

\iind Then $(-n)\v = -n\v$ and $n\v \isosense \v$,

\iind but by part~(vi) $\NOT\, (-n\v) \isosense n\v$,

\iind so $\NOT\, (-n)\v \isosense \v$.

\ind This shows that $\forall n:\Z^+\ \NOT\, (-n)\v \isosense \v$.

\ind Thus $\forall n:\Z\ (n\v \isosense \v \iff n > 0)$.

This shows that $\forall\v\!\apart\!\0\ \forall n:\Z\ (n\v \isosense \v \iff n >
0)$.

\medbreak

(ix)

Consider any positive vector $\u \equiv \vec ab$.

\ind By theorem~3.26(ix) $a \apart b$.

\ind Consider any $n:\Z^+$.

\iind By theorem~2.8(iii) $\exists^\infty c\ \B(a,c,b)$,

\iind so choose separate points $c_1,\ldots c_n$ such that $\B(a,c_1,b), \ldots
\B(a,c_n,b)$.

\iind Then by theorem~3.26(iii) $\apart\!(\vec a{c_1},\ldots \vec a{c_n})$.

\iind Also, by theorem~2.23(iii) $b \sim_a c_1,\ldots c_n$,

\iind so $\u \isosense \vec a{c_1},\ldots \vec a{c_n}$.

\iind Thus $\exists^\# \v_1,\ldots \v_n\ \u \isosense \v_1,\ldots \v_n$.

\ind This shows that $\forall n:\Z^+\ \exists^\# \v_1,\ldots \v_n\ \u \isosense
\v_1,\ldots \v_n$,

\ind i.e., $\exists^\infty \v\ \u \isosense \v$.

This shows that $\forall\u\!\apart\!\0\ \exists^\infty \v\ \u \isosense \v$.

\medbreak

(x)

Consider any line $l$, any separate points $a,b\from l$, and any points
$c_1,\ldots c_n\from l$.

\ind By theorem~2.11 choose points $d_1,d_2 \from l$ such that $\B(d_1,a,d_2)$
and $\B(d_1,b,d_2)$ and $\forall i:\set{1,\ldots n}\ \B(d_1,c_i,d_2)$.

\ind Then $c_1,\ldots c_n, a \sim_{d_1} d_2$ and $c_1,\ldots c_n, a \sim_{d_2}
d_1$,

\ind so $\vec{d_1}{c_1}, \ldots \vec{d_1}{c_n} \isosense \vec{d_1}{d_2}
\isosense \vec{d_1}a$ and $\vec{d_2}{c_1}, \ldots \vec{d_2}{c_n} \isosense
\vec{d_2}{d_1} \isosense \vec{d_2}a$,

\ind so by part~(vii) $\vec{c_1}{d_1}, \ldots \vec{c_n}{d_1} \isosense
\vec a{d_1}$ and $\vec{c_1}{d_2}, \ldots \vec{c_n}{d_2} \isosense \vec a{d_2}$.
\ind Since $\B(d_1,a,d_2)$ we have $d_1 \simapart_{al} d_2$,

\ind so $d_1; d_2 \sim_{al} b$, i.e., $d_1; d_2 \sim_a b$,

\ind so $\vec a{d_1}; \vec a{d_2} \isosense \vec ab$,

\ind giving $\vec{c_1}{d_1}, \ldots \vec{c_n}{d_1} \isosense \vec ab \OR
\vec{c_1}{d_2}, \ldots \vec{c_n}{d_2} \isosense \vec ab$.

\ind Thus $\exists d\from l\ \vec{c_1}d, \ldots \vec{c_n}d \isosense \vec
ab$.

This shows that $\forall l\ \forall^\# a,b\from l\ \forall c_1,\ldots c_n\from
l\ \exists d\from l\ \vec{c_1}d, \ldots \vec{c_n}d \isosense \vec ab$.

\medbreak

(xi)

Consider any line $l$ and any points $a,b,c,d\in l$ such that $\T(a,b,c,d)$.

\ind Choose points $e,f$ such that $\B_4(e,a,b,f)$ and $\B_4(e,c,d,f)$.

\ind Then by part~(iv) $\vec ab \isosense \vec eb \isosense \vec ef \isosense
\vec ed \isosense \vec cd$.

This shows that $\forall l\ \forall a,b,c,d,\from l\ (\T(a,b,c,d) \imp \vec ab
\isosense \vec cd)$.

Conversely consider any line $l$ and any points $a,b,c,d\in l$ such that $\vec
ab \isosense \vec cd$.

\ind By part~(ii) $\vec ab, \vec cd \apart \0$,

\ind so $a \apart b$ and $c \apart d$,

\ind so by theorem~2.27(vi) $\T(a,b,c,d) \OR \T(b,a,c,d)$.

\ind If $\T(b,a,c,d)$ then, as just shown, this implies $\vec ba \isosense
\vec cd \isosense \vec ab$, contrary to part~(vi);

\ind so in fact $\T(a,b,c,d)$.

This shows that $\forall l\ \forall a,b,c,d\from l\ (\vec ab \isosense \vec cd
\imp \T(a,b,c,d))$.

Thus $\forall l\ \forall a,b,c,d\from l\ (\vec ab \isosense \vec cd \iff
\T(a,b,c,d))$. \qed }

\defn Define a binary relation $\propapart$ on vectors by
$$\eqalignno{
\u \propapart \v
&\iff \exists a,b,c\ (\u = \vec ab \and \v = \vec ac \and a,b,c \cl) &(a)\cr
&\iff \forall a,b,c\ (\u = \vec ab \and \v = \vec ac \imp a,b,c \cl) &(b)\cr
&\iff \forall a,b,c,d\ (\u = \vec ab \and \v = \vec cd \imp a \apart b \and c
\apart d \and ab \apart cd) &(c)
}$$
and a binary relation $\propto$ on vectors by
$$\eqalignno{
\u \propto \v
&\iff \exists a,b,c\ (\u = \vec ab \and \v = \vec ac \and a \apart b,c \and
ab = ac) &(a)\cr
&\iff \forall a,b,c\ (\u = \vec ab \and \v = \vec ac \imp a \apart b,c \and
ab = ac) &(b)\cr
&\iff \exists a,b,c,d\ (\u = \vec ab \and \v = \vec cd \and a \apart b \and
c \apart d \and ab \preparallel cd) &(c)\cr
&\iff \forall a,b,c,d\ (\u = \vec ab \and \v = \vec cd
\imp a \apart b \and c \apart d \and ab \preparallel cd) &(d)
}$$

\theorem 3.32.

\item{(i)} The three conditions for $\propapart$ are equivalent

\item{(ii)} The four conditions for $\propto$ are equivalent

\item{(iii)} $\forall\u,\v\ (\u \propapart \v \imp \u,\v \apart \0)$

\item{(iv)} $\forall\u,\v\ (\u \propto \v \imp \u,\v \apart \0)$

\item{(v)} $\forall\u,\v\!\apart\!\0\ (\u \propto \v \iff \NOT\, \u \propapart
\v)$

\item{(vi)} $\propapart$ is a distinction relation on positive vectors

\item{(vii)} $\propto$ is an equivalence relation on positive vectors

\item{(viii)} $\forall\u,\v\ (\u \propto \v \iff \u \isosense \v \OR -\u
\isosense \v)$

\item{(ix)} $\forall\u\!\apart\!\0\ \u \propto -\u$

\item{(x)} $\forall\u,\v\ (\u \propapart \v \iff \u+\v \propapart \v)$

\item{(xi)} $\forall\u,\v,\w\ (\u+\v \propapart \w \imp \u;\v \propapart \w)$

\item{(xii)} $\forall\u,\v,\w\ (\u,\v \propto \w \and \u+\v \apart \0 \imp
\u+\v \propto \w)$

\item{(xiii)} $\forall\v\!\apart\!\0\ \forall n:\Z^{\ne0}\ n\v \propto \v$

\item{(xiv)} $\forall\u_1,\ldots \u_k\!\apart\!\0\ \exists^\infty \v\
\u_1,\ldots \u_k \propapart \v$

\item{(xv)} $\forall\u\!\apart\!\0\ \exists^\infty \v\ \u \propto \v$

\item{(xvi)} $\forall l\ \forall a,b,c,d\ (\vec ab \propto \vec cd \and a,b,c
\in l \imp d \in l)$

\item{(xvii)} $\forall P\ \forall a,b,c,d\ (\vec ab \propto \vec cd \and a,b,c
\in P \imp d \in P)$

\indentedlayout{

\proof

(i)

We compare the three conditions~(a)--(c) for $\propapart$.

Consider any vectors $\u,\v$.

\ind Assume condition~(b).

\iind Choose an arbitrary point $a$.

\iind By theorem~3.25(i) choose the points $b,c$ such that $\u = \vec ab$
and $\v = \vec ac$.

\iind Then by condition~(b) $a,b,c$ are contralinear.

\iind Thus $\exists a,b,c\ (\u = \vec ab \and \v = \vec ac \and a,b,c \cl)$,
i.e., condition~(a).

\ind This shows that condition~(b) implies condition~(a).

\ind Assume condition~(a).

\iind Choose contralinear points $a,b,c$ such that $\u = \vec ab$ and $\v =
\vec ac$.

\iind Consider any points $a',b',c',d'$ such that $\u = \vec{a'}{b'}$ and $\v
= \vec{c'}{d'}$.

\iiind Since $a \apart b,c$ theorem~3.26(ix) gives $\u,\v \apart \0$ and
so $a' \apart b'$ and $c' \apart d'$.

\iiind Hence by theorem~3.25(x) $\vec ab \congB \u \congB \vec{a'}{b'}$
and $\vec ac \congB \v \congB \vec{c'}{d'}$,

\iiind so by theorem~3.24(vii) $a'b' \preparallel ab \meets_a ac \preparallel
c'd'$,

\iiind so by theorem~3.4(x) $a'b' \apart c'd'$.

\iind This shows that $\forall a',b',c',d'\ (\u = \vec{a'}{b'} \and \v
= \vec{c'}{d'} \imp a' \apart b' \and c' \apart d' \and a'b' \apart c'd')$,
i.e., condition~(c).

\ind This shows that condition~(a) implies condition~(c).

\ind Assume condition~(c).

\iind Consider any points $a,b,c$ such that $\u = \vec ab$ and $\v = \vec ac$.

\iiind By condition~(c) $a \apart b,c$ and $ab \apart ac$,

\iiind so $a,b,c$ are contralinear.

\iind This shows that $\forall a,b,c\ (\u = \vec ab \and \v = \vec ac \imp
a,b,c \cl)$, i.e., condition~(b).

\ind This shows that condition~(c) implies condition~(b).

This shows that the three conditions for $\propapart$ are equivalent.

\medbreak

(ii)

We compare the four conditions~(a)--(d) for $\propto$.

Consider any vectors $\u,\v$.

\ind Assume condition~(a).

\iind Choose points $a,b,c$ such that $\u = \vec ab$ and $\v = \vec ac$ and $a
\apart b,c$ and $ab = ac$.

\iind By theorem~3.4(i) $ab \preparallel ac$,

\iind so $\exists a,b,c,d\ (\u = \vec ab \and \v = \vec cd \and a \apart b \and
c \apart d \and ab \preparallel cd)$, i.e., condition~(c).

\ind This shows that condition~(a) implies condition~(c).

\ind Assume condition~(c).

\iind Choose points $a,b,c,d$ such that $\u = \vec ab$ and $\v = \vec cd$ and
$a \apart b$ and $c \apart d$ and $ab \preparallel cd$.

\iind Consider any points $a',b',c',d'$ such that $\u = \vec{a'}{b'}$ and $\v
= \vec{c'}{d'}$.

\iiind Then $\vec ab = \u = \vec{a'}{b'}$ and $\vec cd = \v = \vec{c'}{d'}$,

\iiind so by theorem~3.25(x) $\vec ab \congB \vec{a'}{b'}$ and $\vec cd
\congB \vec{c'}{d'}$,

\iiind so by theorem~3.24(vii) $a' \apart b'$ and $c' \apart d'$ and $a'b'
\preparallel ab \preparallel cd \preparallel c'd'$.

\iind This shows that $\forall a',b',c',d'\ (\u = \vec{a'}{b'} \and \v
= \vec{c'}{d'} \imp a' \apart b' \and c' \apart d' \and a'b' \preparallel
c'd')$, i.e., condition~(d).

\ind This shows that condition~(c) implies condition~(d).

\ind Assume condition~(d).

\iind Consider any points $a,b,c$ such that $\u = \vec ab$ and $\v = \vec ac$.

\iiind By (d), $a \apart b,c$ and $ab \preparallel ac$,

\iiind so by theorem~3.8(i) $ab = ac$.

\iind This shows that $\forall a,b,c\ (\u = \vec ab \and \v = \vec ac \imp a
\apart b,c \and ab = ac)$, i.e., condition~(b).

\ind This shows that condition~(d) implies condition~(b).

\ind Assume condition~(b).

\iind Choose an arbitrary point $a$.

\iind Choose the points $b,c$ such that $\u = \vec ab$ and $\v = \vec ac$.

\iind Then by condition~(b) $a \apart b,c$ and $ab = ac$.

\iind This proves $\exists a,b,c\ (\u = \vec ab \and \v = \vec ac \and a \apart
b,c \and ab = ac)$, i.e., condition~(a)

\ind This shows that condition~(b) implies condition~(a).

This shows that the four conditions for $\propto$ are equivalent.

\medbreak

(iii)

Consider any vectors $\u,\v$ such that $\u \propapart \v$.

\ind Choose points $a,b,c$ such that $\u = \vec ab$ and $\v = \vec ac$ and
$a,b,c$ are contralinear.

\ind Then $a \apart b,c$,

\ind so by theorem~3.26(ix) $\u,\v \apart \0$.

This shows that $\forall\u,\v\ (\u \propapart \v \imp \u,\v \apart \0)$.

\medbreak

(iv)

Consider any vectors $\u,\v$ such that $\u \propto \v$.

\ind Choose points $a,b,c$ such that $\u = \vec ab$ and $\v = \vec ac$ and
$a \apart b,c$ and $ab = ac$.

\ind By theorem~3.26(ix) $\u,\v \apart \0$.

This shows that $\forall\u,\v\ (\u \propto \v \imp \u,\v \apart \0)$.

\medbreak

(v)

Consider any vectors $\u,\v \apart \0$.

\ind Suppose $\u \propto \v$ and $\u \propapart \v$.

\iind Since $\u \propapart \v$ choose points $a,b,c$ such that $\u = \vec ab$
and $\v = \vec ac$ and $a,b,c$ are contralinear.

\iind But since $\u \propto \v$ we also have $ab = ac$.

\iind This is a contradiction.

\ind This shows that $\u \propto \v \imp \NOT\, \u \propapart \v$.

\ind Suppose $\NOT\, \u \propapart \v$.

\iind Choose an arbitrary point $a$.

\iind Choose the points $b,c$ such that $\u = \vec ab$ and $\v = \vec ac$.

\iind Then by theorem~3.26(ix) $a \apart b$ and $a \apart c$,

\iind but $a,b,c$ are not contralinear.

\iind Thus $c \in ab$,

\iind so $ab = ac$.

\iind Thus $\u \propto \v$.

\ind This shows that $\NOT\, \u \propapart \v \imp \u \propto \v$.

This shows that $\forall\u,\v\!\apart\!\0\ (\u \propto \v \iff \NOT\, \u
\propapart \v)$.

\medbreak

(vi)

There are three conditions to check for a distinction relation on positive
vectors.

(a) Co-reflexivity.

Consider any positive vectors $\u,\v$ such that $\u \propapart \v$.

\ind Choose points $a,b,c$ such that $\u \equiv \vec ab$ and $\v \equiv \vec
ac$ and $a,b,c$ are contralinear.

\ind Then $b \apart c$,

\ind so by theorem~3.26(iii) $\u \apart \v$.

This shows that $\forall\u,\v\!\apart\!\0\ (\u \propapart \v \imp \u \apart
\v)$.

(b) Symmetry.

It is immediate that $\forall\u,\v\!\apart\!\0\ (\u \propapart \v \imp \v
\propapart \u)$.

(c) Co-transitivity.

Consider any positive vectors $\u,\v,\w$ such that $\u \propapart \w$.

\ind Choose points $a,b,d$ such that $\u = \vec ab$ and $\w = \vec ad$ and
$a,b,d$ are contralinear.

\ind Choose the point $c$ such that $\v = \vec ac$.

\ind Then $a \apart b,d$ and $ab \apart ad$,

\ind and by theorem~3.26(ix) $a \apart c$,

\ind so $ab \apart ac \OR ac \apart ad$,

\ind so $a,b,c$ are contralinear or $a,c,d$ are contralinear,

\ind so $\u \propapart \v \OR \v \propapart \w$.

This shows that $\forall\u,\v,\w\!\apart\!\0\ (\u \propapart \w \imp \u
\propapart \v \OR \v \propapart \w)$.

This verifies that $\propapart$ is a distinction relation on positive vectors.

\medbreak

(vii) It follows from parts~(v,vi) that $\propto$ is an equivalence relation on
positive vectors.

\medbreak

(viii)

Consider any vectors $\u,\v$.

\ind Suppose $\u \propto \v$.

\iind Choose points $a,b,c$ such that $\u = \vec ab$ and $\v = \vec ac$ and $a
\apart b,c$ and $ab = ac$.

\iind Then $b \sim_{a,ab} c \OR b \simapart_{a,ab} c$,

\iind i.e., $b \sim_a c \OR \B(b,a,c)$.

\iind If $b \sim_a c$ then $\u \isosense \v$.

\iind If $\B(b,a,c)$ then by theorem~3.24(ii) and theorem~3.31(iv)
$-\u = \vec ba \isosense \vec ac = \v$.

\iind Thus $\u \isosense \v \OR -\u \isosense \v$.

\ind This shows that $\u \propto \v \imp \u \isosense \v \OR -\u \isosense \v$.

\ind Conversely suppose $\u \isosense \v$.

\iind Choose points $a,b,c$ such that $\u = \vec ab$ and $\v = \vec ac$ and $b
\sim_a c$.

\iind Then $a \apart b,c$ and $ab = ac$.

\iind Thus $\u \propto \v$.

\ind This shows that $\u \isosense \v \imp \u \propto \v$.

\ind Alternatively suppose $-\u \isosense \v$.

\iind Choose points $a,b,c$ such that $-\u = \vec ab$ and $\v = \vec ac$ and $b
\sim_a c$.

\iind Then $a \apart b,c$ and $ab = ac$.

\iind By theorem~3.25(i) choose the point $b^*$ such that $\vec ba = \vec
a{b^*}$.

\iind Then by part~(i) $\u = \vec ba = \vec a{b^*}$,

\iind and by theorem~3.25(x) $\vec ba \congB \vec a{b^*}$,

\iind so by theorem~3.24(xv) $\B(b,a,b^*)$,

\iind so $a \apart b^*$ and $ab^* = ab = ac$.

\iind Thus $\u \propto \v$.

\ind This shows that $-\u \isosense \v \imp \u \propto \v$.

\ind Thus $\u \propto \v \iff \u \isosense \v \OR -\u \isosense \v$.

This shows that $\forall\u,\v\ (\u \propto \v \iff \u \isosense \v \OR -\u
\isosense \v)$.

\medbreak

(ix)

Consider any positive vector $\u \equiv \vec ab$.

\ind By theorem~3.25(i) choose the point $c$ such that $-\u = \vec ac$.

\ind By theorem~3.26(ix) $a \apart b$,

\ind so by theorem~3.25(x) $\vec ba \congB \vec ac$,

\ind so by theorem~3.24(xv) $\B(b,a,c)$,

\ind so $ab = ac$,

\ind so $\u \propto -\u$.

This shows that $\forall\u\!\apart\!\0\ \u \propto -\u$.

\medbreak

(x)

Consider any vectors $\u,\v$ such that $\u \propapart \v$.

\ind Choose an arbitrary point $a$.

\ind By theorem~3.25(i) choose the points $b,c$ such that $\v = \vec ab$
and $\u+\v = \vec ac$.

\ind By part~(iii) $\v \apart \0$,

\ind so by part~(ix) $\vec bc = \vec ac - \vec ab = (\u+\v)-\v = \u
\propapart \v \propto -\v = \vec ba$,

\ind so the points $a,b,c$ are contralinear,

\ind so $\u+\v = \vec ac \propapart \vec ab = \v$.

This shows that $\forall\u,\v\ (\u \propapart \v \imp \u+\v \propapart \v)$.

Conversely consider any vectors $\u,\v$ such that $\u+\v \propapart \v$.

\ind Then $\v \apart \0$, so by part~(ix) $\u+\v \propapart \v \propto -\v$,

\ind so, by what has just been proved, $\u = (\u+\v)-\v \propapart -\v \propto
\v$.

This shows that $\forall\u,\v\ (\u+\v \propapart \v \imp \u \propapart \v)$.

Thus $\forall\u,\v\ (\u \propapart \v \iff \u+\v \propapart \v)$.

\medbreak

(xi)

Consider any vectors $\u,\v,\w$ such that $\u+\v \propapart \w$.

\ind By part~(iii) $\u+\v \apart \0$ and $\w \apart \0$,

\ind so by theorem~3.27(vii) $\u;\v \apart \0$.

\ind Suppose $\u \apart \0$.

\iind Then by part~(vi) $\u+\v \propapart \u \OR \u \propapart \w$.

\iind Suppose $\u+\v \propapart \u$.

\iiind Then by part~(x) $\v \propapart \u$,

\iiind so by part~(vi) $\v \propapart \w \OR \w \propapart \u$.

\iind This shows that $\u+\v \propapart \u \imp \v \propapart \w \OR \w
\propapart \u$.

\iind Hence in both cases $\u;\v \propapart \w$.

\ind This shows that $\u \apart \0 \imp \u;\v \propapart \w$.

\ind Similarly $\v \apart \0 \imp \u;\v \propapart \w$.

\ind Hence in both cases $\u;\v \propapart \w$.

This shows that $\forall\u,\v,\w\ (\u+\v \propapart \w \imp \u;\v \propapart
\w)$.

\medbreak

(xii)

Consider any vectors $\u,\v,\w$ such that $\u,\v \propto \w$ and $\u+\v \apart
\0$.

\ind By part~(iii) $\u,\v,\w \apart \0$.

\ind Suppose $\u+\v \propapart \w$.

\iind Then by part~(xi) $\u;\v \propapart \w$.

\iind But $\u \propapart \w$ contradicts the hypothesis $\u \propto \w$, by
part~(v),

\iind and $\v \propapart \w$ contradicts the hypothesis $\v \propto \w$.

\iind So this case is impossible.

\ind This shows that $\NOT\, \u+\v \propapart \w$.

\ind So since $\u+\v \apart \0$ and $\w \apart \0$ part~(v) gives $\u+\v \propto
\w$.

This shows that $\forall\u,\v,\w\ (\u,\v \propto \w \and \u+\v \apart \0 \imp
\u+\v \propto \w)$.

\medbreak

(xiii)

Consider any positive vector $\v$.

\ind By theorem~3.29(viii) $\forall n:\Z^+\ n\v \apart 0\v \equiv \0$,

\ind so by induction on $n$, using part~(xii), $\forall n:\Z^+\ n\v \propto \v$.

This shows that $\forall\v\!\apart\!\0\ \forall n:\Z^+\ (n\v \apart \0 \and n\v
\propto \v)$.

Consider any positive vector $\v$ and any $n:\Z^+$.

\ind By theorem~3.28(i) $-\v \apart -\0 \equiv \0$,

\ind so $n(-\v) \apart \0$,

\ind and, using part~(ix), $(-n)\v \equiv n(-\v) \propto -\v \propto \v$.

This shows that $\forall\v\!\apart\!\0\ \forall n:\Z^+\ (-n)\v \propto \v$.

Hence $\forall\v\!\apart\!\0\ \forall n:\Z^{\ne0}\ n\v \propto \v$.

\medbreak

(xiv)

Consider any positive vectors $\u_1,\ldots \u_k$.

\ind Choose an arbitrary point $a$.

\ind Choose the points $b_1,\ldots b_k$ such that $\u_1 = \vec a{b_1},\
\ldots\ \u_k = \vec a{b_k}$.

\ind By theorem~3.26(ix) $a \apart b_1,\ldots b_k$.

\ind Choose an arbitrary plane $P$.

\ind Consider any $n:\Z^+$.

\iind By theorem~2.8(v) choose separate points $c_1,\ldots c_n\from P$ such that
$c_1,\ldots c_n \out ab_1,\ldots ab_k$.

\iind By theorem~3.26(iii) $\apart\!(\vec a{c_1},\ldots \vec a{c_n})$.

\iind For each $m:\set{1,\ldots n}$ and $j:\set{1,\ldots k}$, the points
$a,c_m,b_j$ are contralinear, so $\u_j \propapart \vec a{c_m}$.

\iind Thus $\exists^\#\v_1,\ldots \v_n\ \u_1,\ldots \u_k \propapart
\v_1,\ldots\v_n$.

\ind This shows that $\forall n:\Z^+\ \exists^\#\v_1,\ldots \v_n\ \u_1,\ldots
\u_k \propapart \v_1,\ldots\v_n$,

\ind i.e., $\exists^\infty \v\ \u_1,\ldots \u_k \propapart \v$.

This shows that $\forall\u_1,\ldots \u_k\!\apart\!\0\ \exists^\infty \v\
\u_1,\ldots \u_k \propapart \v$.

\medbreak

(xv) follows immediately from part~(viii) and theorem~3.31(ix).

\medbreak

(xvi)

Consider any line $l$ and any points $a,b,c,d$ such that $\vec ab \propto \vec
cd$ and $a,b,c \in l$.

\ind Then $a \apart b$ and $c \apart d$ and $ab \preparallel cd$,

\ind but $c \in l = ab$ and $c \in cd$,

\ind so by theorem~3.8(i) $l = cd$,

\ind so $d \in l$.

This shows that $\forall l\ \forall a,b,c,d\ (\vec ab \propto \vec cd \and a,b,c
\in l \imp d \in l)$.

\medbreak

(xvii)

Consider any plane $P$ and any points $a,b,c,d$ such that $\vec ab \propto \vec
cd$ and $a,b,c \in P$.

\ind Then $a \apart b$ and $c \apart d$ and $ab \preparallel cd$,

\ind and $ab \liesin P$,

\ind so since $c \in P,cd$ theorem~3.4(xi) gives $cd \liesin P$,

\ind so $d \in P$.

This shows that $\forall P\ \forall a,b,c,d\ (\vec ab \propto \vec cd \and a,b,c
\in P \imp d \in P)$. \qed }

\medbreak\f
Now we are ready to define proportionality of vectors: $\u$ is to $\v$ as $\x$
is to $\y$. First however we must define it subject to a restriction, $\u
\propapart \x$.

\defn For any vectors $\u,\v,\x,\y$, define
$$ \propA\u\v\x\y \iff \u \propto \v \and \x \propto \y \and \u \propapart \x
\and \x-\u \propto \y-\v. $$

\theorem 3.33.

\item{(i)} $\forall\u,\v,\x\ (\u \propto \v \and \u \propapart \x \imp
\exists!\y\ \propA\u\v\x\y)$

\item{(ii)} $\forall\u,\v,\x,\y\ (\propA\u\v\x\y \imp \u,\v,\x,\y \apart \0)$

\item{(iii)} $\forall\u,\v,\x,\y\ (\propA\u\v\x\y \imp (\u \apart \v \iff \x
\apart \y))$

\item{(iv)} $\forall\u,\v,\x,\y\ (\propA\u\v\x\y \imp (\u \isosense \v \iff \x
\isosense \y))$

\item{(v)} $\forall\u,\v\ (\u \propapart \v \imp \propA\u\u\v\v)$

\item{(vi)} $\forall\u,\v,\x,\y\ (\propA\u\v\x\y \imp \propA\v\u\y\x)$

\item{(vii)} $\forall\u,\v,\w,\x,\y,\z\ (\propA\u\v\x\y \and \propA\v\w\y\z \imp
\propA\u\w\x\z)$

\item{(viii)} $\forall\u,\v,\x,\y\ (\propA\u\v\x\y \imp \propA\x\y\u\v)$

\item{(ix)} $\forall\u,\v,\w,\x,\y,\z\ (\propA\u\v\w\x \and \propA\w\x\y\z
\and \u \propapart \y \imp \propA\u\v\y\z)$

\item{(x)} $\forall\u,\v,\x,\y\ (\propA\u\v\x\y \iff
\propA{(\u+\x)}{(\v+\y)}\x\y)$

\item{(xi)} $\forall\u,\v,\x,\y\ (\propA\u\v\x\y \imp \propA{-\u}{-\v}\x\y)$

\indentedlayout{

\proof

(i)

Consider any vectors $\u,\v,\x$ such that $\u \propto \v$ and $\u \propapart
\x$.

\ind Choose an arbitrary point $o$.

\ind Choose the points $a,b,c$ such that $\u = \vec oa$ and $\v = \vec ob$ and
$\x = \vec oc$.

\ind By theorem~3.32(iii,iv) $\u,\v,\x \apart \0$,

\ind so by theorem~3.26(ix) $o \apart a,b,c$,

\ind and since $\u \propto \v$ we have $oa = ob$,

\ind so define the lines $l \equiv oa$ and $m \equiv oc$.

\ind Since $\u \propapart \x$ we have $o,a,c$ contralinear,

\ind so define the plane $P \equiv oac$, with $l,m,ac \liesin P$ and $o,a,b,c
\in P$;

\ind also $l \meets_o m$, so $c \out l$ and $a,b \out m$,

\ind so $ac \apart l,m$, so $l \meets_a ac$ and $m \meets_c ac$.

\ind By theorem~3.8(i) choose the line $n$ such that $b \in n$ and $ac
\preparallel n$.

\ind By theorem~3.4(xi) $n \liesin P$.

\ind Since $m \meets ac \preparallel n$ theorem~3.4(ix) gives $m \meets n$,

\ind so choose the point $d$ such that $m \meets_d n$.

\ind Since $l \meets ac \preparallel n$ theorem~3.4(ix) gives $l \meets n$,

\ind so $l \meets_b n$, so $o \out n$, so $o \apart d$,

\ind and also $od = m = oc$,

\ind so $\x \propto \vec od$.

\ind Since $b \out m$ and $d \in m$ we have $b \apart d$ and $ac \preparallel n
= bd$,

\ind so $\x-\u = \vec oc - \vec oa = \vec ac \propto \vec bd \equiv \vec bo +
\vec od = \vec od - \v$,

\ind so $\propA\u\v\x{\vec od}$.

\ind Thus $\exists\y\ \propA\u\v\x\y$.

\ind Conversely consider any vectors $\y_1,\y_2$ such that $\propA\u\v\x{\y_1}$
and $\propA\u\v\x{\y_2}$.

\iind Choose the points $d_1,d_2$ such that $\y_1 = \vec o{d_1}$ and $\y_2 =
\vec o{d_2}$.

\iind Then $\y_1 \propto \x \propto \y_2$, so $o \apart d_1,d_2$ and $od_1 = m
= od_2$, i.e., $d_1,d_2 \in m$.

\iind Also $\vec b{d_1} \equiv \vec bo + \vec o{d_1} =
\y_1 - \v \propto \x - \u \propto \y_2 - \v = \vec bo + \vec o{d_2} \equiv \vec
b{d_2}$,

\iind so $b \apart d_1,d_2$ and $bd_1 = bd_2$.

\iind Now since $b \out m$ we have $bd_1 \apart m$,

\iind so since $d_1,d_2 \in bd_1,m$ theorem~1.2 gives $d_1 = d_2$,

\iind so $\y_1 = \y_2$.

\ind This shows that $\exists^{\le1}\y\ \propA\u\v\x\y$.

\ind Thus $\exists!\y\ \propA\u\v\x\y$.

This shows that $\forall\u,\v,\x\ (\u \propto \v \and \u \propapart \x \imp
\exists!\y\ \propA\u\v\x\y)$.

\medbreak

(ii) is immediate from theorem~3.32(iv).

\medbreak

(iii)

Consider any vectors $\u,\v,\w,\x$ such that $\propA\u\v\x\y$.

\ind Since $\u\propto\v$ choose points $o,a,b$ such that $\u = \vec oa$ and
$\v = \vec ob$ and $o \apart a,b$ and $oa = ob$.

\ind Choose the points $c,d$ such that $\x = \vec oc$ and $\y = \vec od$.

\ind Since $\x\propto\y$ we have $o \apart c,d$ and $oc = od$.

\ind Since $\u \propapart \x$ the points $o,a,c$ are contralinear.

\ind Suppose $\u \apart \v$.

\iind By theorem~3.26(ix) $a \apart b$.

\iind Also $\vec ac = \vec oc - \vec oa = \x-\u \propto \y-\v = \vec od - \vec
ob = \vec bd$,

\iind so by theorem~3.32(iv) $\vec bd \apart \0$,

\iind so by theorem~3.26(ix) $b \apart d$,

\iind so $ac \preparallel bd$,

\iind but $c \out oa = ab$, so $b \out ac$, so $ac \apart bd$,

\iind so by theorem~3.4(iv) $ac \parallel bd$,

\iind so $c \apart d$,

\iind so by theorem~3.26(ix) $\x \apart \y$.

\ind This shows that $\u \apart \v \imp \x \apart \y$.

\ind The converse is similar.

This shows that $\forall\u,\v,\x,\y\ (\propA\u\v\x\y \imp (\u \apart \v \iff \x
\apart \y))$.

\medbreak

(iv)

Consider any vectors $\u,\v,\x,\y$ such that $\propA\u\v\x\y$.

\ind Suppose $\u \isosense \v$.

\iind Choose points $o,a,b$ such that $\u = \vec oa$ and $\v = \vec ob$ and $a
\sim_o b$.

\iind By theorem~3.25(i) choose the points $c,d$ such that $\x = \vec oc$ and
$\y = \vec od$.

\iind By part~(ii) $\u,\v,\x,\y \apart \0$.

\iind Since $\u \propapart \x$ the points $o,a,c$ are contralinear,

\iind so, since $\u \propto \v$ and $\x \propto \y$, this gives $a \out oc =
od$, so $d \out oa = ob$,

\iind so $a \apart c$ and $b \apart d$.

\iind Define the plane $P \equiv oac$.

\iind Then $b \in oa \liesin P$ and $d \in oc \liesin P$.

\iind Also $\vec ac = \vec oc - \vec oa = \x - \u \propto \y - \v = \vec od -
\vec ob = \vec bd$,

\iind so by theorem~3.25(x) $\vec ac \congB \vec bd$,

\iind so by theorem~3.24(vii) $ac \preparallel bd$.

\iind Since $d \out oa$ we also have $oa \apart bd$,

\iind so since $a \sim_o b$ theorem~3.10(v) gives $c \sim_o d$,

\iind so $\x \isosense \y$.

\ind This shows that $\u \isosense \v \imp \x \isosense \y$.

\ind The converse is similar.

This shows that $\forall\u,\v,\x,\y\ (\propA\u\v\x\y \imp (\u \isosense \v \iff
\x \isosense \y))$.

\medbreak

(v)

Consider any vectors $\u,\v$ such that $\u \propapart \v$.

\ind By theorem~3.32(iii) $\u,\v \apart \0$,

\ind so by theorem~3.32(vii) $\u \propto \u$ and $\v \propto \v$.

\ind By theorem~3.32(vi) $\u \apart \v$,

\ind so by theorem~3.28(iv) $\v-\u \apart \0$,

\ind so by theorem~3.32(vii) $\v-\u \propto \v-\u$.

\ind Thus $\propA\u\u\v\v$.

This shows that $\forall\u,\v\ (\u \propapart \v \imp \propA\u\u\v\v)$.

\medbreak

(vi) is immediate.

\medbreak

(vii)

Consider any vectors $\u,\v,\w,\x,\y,\z$ such that $\propA\u\v\x\y$ and
$\propA\v\w\y\z$.

\ind By part~(ii) $\u,\v,\w,\x,\y,\z \apart \0$,

\ind and $\u \propto \v \propto \w$ and $\x \propto \y \propto \z$,

\ind so $\u \propto \w$ and $\x \propto \z$.

\ind Also $\u \propapart \x$.

\ind Also $\x-\u \propto \y-\v \propto \z-\w$,

\ind so by theorem~3.32(iv) $\x-\u,\y-\v,\z-\w \apart \0$,

\ind so $\x-\u \propto \z-\w$.

\ind Thus $\propA\u\w\x\z$.

This shows that $\forall\u,\v,\w,\x,\y,\z\ (\propA\u\v\x\y \and \propA\v\w\y\z
\imp \propA\u\w\x\z)$.

\medbreak

(viii) is immediate, using theorem~3.32(ix).

\medbreak

(ix)

First we prove it under two additional conditions, $\u-\w \propapart \y-\w$ and
$\u\apart\v$.

Consider any vectors $\u,\v,\w,\x,\y,\z$ such that $\propA\u\v\w\x$ and
$\propA\w\x\y\z$ and $\u \propapart \y$ and $\u-\w \propapart \y-\w$ and
$\u\apart\v$.

\ind Then $\u\propto\v$, so choose points $o,a,b$ such that $\u = \vec oa$ and
$\v = \vec ob$ and $o \apart a,b$ and $oa = ob$.

\ind Choose points $c,d$ such that $\w = \vec oc$ and $\x = \vec od$;

\ind then since $\w \propto \x$ we have $o \apart c,d$ and $oc = od$.

\ind Choose points $e,f$ such that $\y = \vec oe$ and $\z = \vec of$;

\ind then since $\y\propto\z$ we have $o \apart e,f$ and $oe = of$.

\ind Define the lines $l \equiv oa = ob$ and $m \equiv oc = od$ and $n \equiv
oe = of$.

\ind Now $\u \propapart \w$ and $\w \propapart \y$ and $\u \propapart \y$,
so $o,a,c$ are contralinear, as are $o,c,e$ and $o,a,e$,

\ind so $c \out l$ and $e \out m$ and $e \out l$,

\ind so $\apart\!(a,c,e)$ and $\apart\!(l,m,n)$,

\ind so $l \meets_o m$ and $m \meets_o n$ and $l \meets_o n$,

\ind so $d \out l$ and $f \out m$ and $f \out l$,

\ind so $\apart\!(b,d,f)$.

\ind Also $\vec ac = \vec oc - \vec oa = \w-\u \propto \x-\v = \vec od -
\vec ob = \vec bd$,

\ind so $ac \preparallel bd$.

\ind Similarly $\vec ce = \vec oe - \vec oc = \y-\w \propto \z-\x = \vec of -
\vec od = \vec df$,

\ind so $ce \preparallel df$.

\ind Also $\vec ca = \vec oa - \vec oc = \u-\w \propapart \y-\w = \vec oe -
\vec oc = \vec ce$,

\ind so $a,c,e$ are contralinear,

\ind so by theorem~3.32(ix) $\vec db \propto \vec bd \propto \vec ac \propto
\vec ca \propapart \vec ce \propto \vec df$,

\ind so $d,b,f$ are contralinear.

\ind Since $\u \apart \v$ part~(iii) gives $\w \apart \x$ and $\y \apart \z$,

\ind so by theorem~3.26(iii) $a \apart b$ and $c \apart d$ and $e \apart f$.

\ind Then $c \out l = ab$, so $b \out ac$, so $ac \apart bd$,

\ind and similarly $e \out m = cd$, so $d \out ce$, so $ce \apart df$.

\ind Hence by theorem~3.4(iv) $ac \parallel bd$ and $ce \parallel df$.

\ind Similarly $f \out l = ab$, so $a \out bf$, so $ae \apart bf$.

\ind Then by theorem~3.19(ii) $ae \parallel bf$,

\ind so by theorem~3.4(iv) $ae \preparallel bf$,

\ind so $\y-\u = \vec oe - \vec oa = \vec ae \propto \vec bf = \vec of -
\vec ob = \z - \v$.

\ind Thus $\propA\u\v\y\z$.

This shows that $\forall\u,\v,\w,\x,\y,\z\ (\propA\u\v\w\x \and \propA\w\x\y\z
\and \u \propapart \y \and \u-\w \propapart \y-\w \and \u \apart \v \imp
\propA\u\v\y\z)$.~(1)

Next we prove the same result with one condition dropped.

Consider any vectors $\u,\v,\w,\x,\y,\z$ such that $\propA\u\v\w\x$ and
$\propA\w\x\y\z$ and $\u \propapart \y$ and $\u\apart\v$.

\ind Then $\u\propto\v$, so choose points $o,a,b$ such that $\u = \vec oa$ and
$\v = \vec ob$ and $o \apart a,b$ and $oa = ob$.

\ind Choose points $c,d$ such that $\w = \vec oc$ and $\x = \vec od$;

\ind then since $\w \propto \x$ we have $o \apart c,d$ and $oc = od$.

\ind Choose points $e,f$ such that $\y = \vec oe$ and $\z = \vec of$;

\ind then since $\y\propto\z$ we have $o \apart e,f$ and $oe = of$.

\ind Now, since $\u \propapart \w$ and $\w \propapart \y$ and $\u \propapart
\y$ we have $o,a,c$ and $o,c,e$ and $o,a,e$ contralinear,

\ind so $\apart\!(a,c,e)$.

\ind By theorem~2.10(ii) choose a point $c' \out oa,oc,oe,ac,ce,ae$,

\ind and define the vector $\w' \equiv \vec o{c'}$.

\ind Then $o,a,c'$ are contralinear, so $\u \propapart \w'$,

\ind and $o,c',c$ are contralinear, so $\w' \propapart \w$,

\ind and $o,c',e$ are contralinear, so $\w' \propapart \y$.

\ind Moreover $c',a,c$ are contralinear,

\ind so $\w'-\u = \vec o{c'} - \vec oa = \vec a{c'} \propapart \vec ac = \vec
oc - \vec oa = \w-\u$,

\ind and similarly $c',c,e$ are contralinear,

\ind so $\w'-\w = \vec o{c'} - \vec oc = \vec c{c'} \propapart \vec ce = \vec
oe - \vec oc = \y-\w$,

\ind and also $c',a,e$ are contralinear,

\ind so $\u-\w' = \vec oa - \vec o{c'} = \vec{c'}a \propapart \vec{c'}e =
\vec oe - \vec o{c'} = \y-\w'$.

\ind Since $\u \propapart \w'$, use part~(i) to choose the vector $\x'$ such
that $\propA\u\v{\w'}{\x'}$.

\ind By part~(viii) $\propA{\w'}{\x'}\u\v$,

\ind so by part~(iii) $\w' \apart \x'$,

\ind so, since $\propA\u\v\w\x$ and $\w' \propapart \w$ and $\w'-\u \propapart
\w-\u$, applying (1) gives $\propA{\w'}{\x'}\w\x$,

\ind so, since $\propA\w\x\y\z$ and $\w' \propapart \y$ and $\w'-\w \propapart
\y-\w$, applying (1) gives $\propA{\w'}{\x'}\y\z$,

\ind so, since $\propA\u\v{\w'}{\x'}$ and $\u \propapart \y$ and
$\u-\w' \propapart \y-\w'$, applying (1) gives $\propA\u\v\y\z$.

This shows that $\forall\u,\v,\w,\x,\y,\z\ (\propA\u\v\w\x \and \propA\w\x\y\z
\and \u \propapart \y \and \u \apart \v \imp \propA\u\v\y\z)$.~(2)

Now we prove the general case.

Consider any vectors $\u,\v,\w,\x,\y,\z$ such that $\propA\u\v\w\x$ and
$\propA\w\x\y\z$ and $\u \propapart \y$.

\ind By part~(ii) $\u \apart \0$,

\ind so by theorem~3.32(xv) choose a vector $\u' \apart \u,\v$ such that $\u
\propto \u'$.

\ind Then $\u' \apart \0$.

\ind We already have $\u \propapart \w$,

\ind so by part~(i) choose the vector $\w'$ such that $\propA\u{\u'}\w{\w'}$.

\ind Then by part~(vi) $\propA{\u'}\u{\w'}\w$,

\ind so by part~(ii) $\w' \apart \0$,

\ind and we have $\w \propto \w'$ and $\w \propapart \y$,

\ind so by part~(i) choose the point $\y'$ such that $\propA\w{\w'}\y{\y'}$.

\ind Then by part~(ii) $\y' \apart \0$,

\ind and by part~(vi) $\propA{\w'}\w{\y'}\y$,

\ind so since $\propA\w\x\y\z$ part~(vii) gives $\propA{\w'}\x{\y'}\z$.

\ind Since $\propA\u{\u'}\w{\w'}$ and $\propA\w{\w'}\y{\y'}$ and $\u \propapart
\y$ and $\u \apart \u'$, (2) gives $\propA\u{\u'}\y{\y'}$.

\ind Since $\propA{\u'}\u{\w'}\w$ and $\propA\u\v\w\x$, part~(vii) gives
$\propA{\u'}\v{\w'}\x$,

\ind so, since $\propA{\w'}\x{\y'}\z$ and $\u' \propto \u \propapart \y \propto
\y'$ and $\u' \apart \v$, (2) gives $\propA{\u'}\v{\y'}\z$,

\ind so since $\propA\u{\u'}\y{\y'}$ part~(vii) gives $\propA\u\v\y\z$.

This shows that $\forall\u,\v,\w,\x,\y,\z\ (\propA\u\v\w\x \and \propA\w\x\y\z
\and \u \propapart \y \imp \propA\u\v\y\z)$.

\medbreak

(x)

First we prove it in the case where $\x \apart \y$.

Consider any vectors $\u,\v,\x,\y$ such that $\x \apart \y$ and
$\propA\u\v\x\y$.

\ind Thus $\u \propto \v$ and $\x \propto \y$ and $\u \propapart \x$ and
$\x-\u \propto \y-\v$.

\ind By theorem~3.32(iv) $\u,\v,\x,\y \apart \0$.

\ind Choose contralinear points $o,a,b$ such that $\u = \vec oa$ and $\x = \vec
ob$.

\ind Choose the points $a',b'$ such that $\v = \vec o{a'}$ and $\y = \vec
o{b'}$.

\ind Then $o \apart a',b'$ and $oa = oa'$ and $ob = ob'$.

\ind Since $\x \apart \y$ part~(iii) gives $\u \apart \v$,

\ind so by theorem~3.26(iii) $b \apart b'$ and $a \apart a'$.

\ind Thus $o \in aa',bb'$.

\ind Define the plane $P \equiv oab$,

\ind giving $oa' = oa \liesin P$ and $ob' = ob \liesin P$, so $o,a,a',b,b' \in
P$.

\ind Choose the points $c,c'$ such that $\u+\x = \vec oc$ and $\v+\y = \vec
o{c'}$.

\ind Then $\vec ac = \vec oc - \vec oa = (\u+\x)-\u = \x$ and $\vec bc =
\vec oc - \vec ob = (\u+\x)-\x = \u$

\ind and $\vec{a'}{c'} = \vec o{c'} - \vec o{a'} = (\v+\y)-\v = \y$ and
$\vec{b'}{c'} = \vec o{c'} - \vec o{b'} = (\v+\y)-\y = \v$,

\ind so by theorem~3.26(ix) $a,b \apart c$ and $a',b' \apart c'$,

\ind and by theorem~3.25(x) $\vec ac \congB \x \congB \vec ob$ and
$\vec{a'}{c'} \congB \y \congB \vec o{b'}$,

\ind so by theorem~3.24(xiii) $c,c' \in P$.

\ind By theorem~3.32(ix) $\v \propto \u \propapart \x \propto -\x \propto -\y$,

\ind so by theorem~3.32(vi) $\u \apart -\x$ and $\v \apart -\y$,

\ind so $\u+\x, \v+\y \apart \0$,

\ind so by theorem~3.26(ix) $o \apart c,c'$.

\ind By theorem~3.32(ix) $\vec ca \propto \vec ac = \x \propapart \u = \vec bc
\propto \vec cb$,

\ind so $a,b,c$ are contralinear.

\ind Also $\vec{c'}{a'} \propto \vec{a'}{c'} = \y \propto \x \propapart \u
\propto \v = \vec{b'}{c'} \propto \vec {c'}{b'}$,

\ind so $a',b',c'$ are contralinear.

\ind Moreover $\vec ac = \x \propto \y = \vec{a'}{c'}$,

\ind so $ac \preparallel a'c'$;

\ind and by theorem~3.32(x) $\vec oa = \u \propapart \u+\x = \vec oc$,

\ind so $o,a,c$ are contralinear,

\ind so $c \out oa = aa'$,

\ind so $a' \out ac$, so $ac \apart a'c'$,

\ind so by theorem~3.4(iv) $ac \parallel a'c'$.

\ind Similarly we show $bc \parallel b'c'$.

\ind It follows that $c \apart c'$.

\ind Also $\vec ab = \vec ob - \vec oa = \x - \u \propto \y - \v = \vec o{b'}
- \vec o{a'} = \vec{a'}{b'}$,

\ind so $ab \preparallel a'b'$,

\ind and since $o,a,b$ are contralinear we have $b \out oa = aa'$, so
$a' \out ab$,

\ind so $ab \apart a'b'$,

\ind so by theorem~3.4(iv) $ab \parallel a'b'$.

\ind Hence by theorem~3.21(i) $o \in cc'$.

\ind Thus $oc = oc'$,

\ind so $\u+\x = \vec oc \propto \vec o{c'} = \v+\y$.

\ind Furthermore by theorem~3.32(x) $\u+\x \propapart \x$.

\ind Finally $\x-(\u+\x) = -\u \propto \u \propto \v \propto -\v =
\y-(\v+\y)$.

\ind This verifies all the conditions for $\propA{(\u+\x)}{(\v+\y)}\x\y$.

This shows that $\forall\u,\v,\x,\y\ (\x \apart \y \and \propA\u\v\x\y \imp
\propA{(\u+\x)}{(\v+\y)}\x\y)$.~(1)

Conversely consider any vectors $\u,\v,\x,\y$ such that $\x \apart \y$ and
$\propA{(\u+\x)}{(\v+\y)}\x\y$.

\ind Thus $\u+\x \propto \v+\y$ and $\x \propto \y$ and $\u+\x \propapart
\x$ and $-\u = \x-(\x+\u) \propto \y-(\y+\v) = -\v$,

\ind so $\u,\v,\x,\y,\u+\x,\v+\y \apart \0$,

\ind and by theorem~3.32(x) $\u \propapart \x$ and $\u \propapart \u+\x$,

\ind and by theorem~3.32(ix) $\u \propto -\u \propto -\v \propto \v$.

\ind Then choose contralinear points $o,a,c$ such that $\u = \vec oa$ and
$\x = \vec oc$.

\ind Also choose points $b,a',b',c'$ such that $\u+\x = \vec ob$ and
$\v = \vec o{a'}$ and $\v+\y = \vec o{b'}$ and $\y = \vec o{c'}$.

\ind Then by theorem~3.26(ix) $o \apart a,a',b,b',c,c'$.

\ind Since $\u \propto \v$ and $\u+\x \propto \v+\y$ and $\x \propto \y$ we
have $oa = oa'$ and $ob = ob'$ and $oc = oc'$.

\ind Now $\vec ab = \vec ob - \vec oa = (\u+\x)-\u = \x = \vec oc$ and
$\vec cb = \vec ob - \vec oc = (\u+\x)-\x = \u = \vec oa$, and similarly
$\vec{a'}{b'} = \y = \vec o{c'}$ and $\vec{c'}{b'} = \v = \vec o{a'}$,

\ind so because $o \apart c,a,c',a'$ theorem~3.25(x) gives
$\vec ab \congB \vec oc$ and $\vec cb \congB \vec oa$ and $\vec{a'}{b'} \congB
\vec o{c'}$ and $\vec{c'}{b'} \congB \vec o{a'}$,

\ind so by theorem~3.24(vii) $a,c \apart b$ and $a',c' \apart b'$.

\ind Define the plane $P \equiv oac$.

\ind Then $a' \in oa' = oa \liesin P$ and $c' \in oc' = oc \liesin P$,

\ind so by theorem~3.24(xiii) $b,b' \in P$ too.

\ind Also $\vec bc \propto \vec cb = \u \propapart \x = \vec ab \propto \vec
ba$, so the points $a,b,c$ are contralinear;

\ind and $\vec{b'}{c'} \propto \vec{c'}{b'} = \v \propto \u \propapart \x
\propto \y = \vec{a'}{b'} \propto \vec{b'}{a'}$,

\ind so the points $a',b',c'$ are also contralinear.

\ind Since $\x \apart \y$ part~(iii) gives $\u+\x \apart \v+\y$,

\ind so by theorem~3.26(iii) $c \apart c'$ and $b \apart b'$.

\ind Since $\vec cb = \u \propto \v = \vec{c'}{b'}$ the definition gives $cb
\preparallel c'b'$,

\ind and since $\vec ab = \x \propto \y = \vec{a'}{b'}$, also $ab \preparallel
a'b'$.

\ind Since $\u+\x \propapart \x$ the points $o,b,c$ are contralinear, so $c
\out ob = bb'$, so $b' \out bc$, so $bc \apart b'c'$,

\ind so by theorem~3.4(iv) $bc \parallel b'c'$.

\ind Since $\u \propapart \u+\x$ the points $o,a,b$ are contralinear, so
$a \out ob = bb'$, so $b' \out ab$, so $ab \apart a'b'$,

\ind so by theorem~3.4(iv) $ab \parallel a'b'$,

\ind so $a \apart a'$.

\ind Thus $o \in aa',bb',cc'$.

\ind Since $o,a,c$ are contralinear we have $a \out oc = cc'$, so $c' \out
ac$, so $ac \apart a'c'$.

\ind Hence by theorem~3.19(ii) $ac \parallel a'c'$,

\ind so $\x-\u = \vec oc - \vec oa = \vec ac \propto \vec{a'}{c'} = \vec o{c'}
- \vec o{a'} = \y-\v$.

\ind This verifies all the conditions for $\propA\u\v\x\y$.

This shows that $\forall\u,\v,\x,\y\ (\x \apart \y \and
\propA{(\u+\x)}{(\v+\y)}\x\y \imp \propA\u\v\x\y)$.~(2)

Now we prove the general case.

Consider any vectors $\u,\v,\x,\y$ such that $\propA\u\v\x\y$.

\ind By part~(ii) $\u,\v,\x,\y \apart \0$,

\ind and $\v \propto \u \propapart \x \propto \y$.

\ind By theorem~3.32(xv) choose a vector $\z \apart \x,\y$ such that $\y
\propto \z$,

\ind and then by part~(i) choose the vector $\w$ such that $\propA\y\z\v\w$,

\ind giving by part~(viii) $\propA\v\w\y\z$.

\ind Then by part~(vii) $\propA\u\w\x\z$.

\ind By (1) $\propA{(\v+\y)}{(\w+\z)}\y\z$ and $\propA{(\u+\x)}{(\w+\z)}\x\z$,

\ind so by parts~(vi,vii) $\propA{(\u+\x)}{(\v+\y)}\x\y$.

This shows that $\forall\u,\v,\x,\y\ (\propA\u\v\x\y \imp
\propA{(\u+\x)}{(\v+\y)}\x\y)$.

Conversely consider any vectors $\u,\v,\x,\y$ such that
$\propA{(\u+\x)}{(\v+\y)}\x\y$.

\ind Thus $\x \propto \y$ and $-\u = \x-(\u+\x) \propto \y-(\v+\y) = -\v$,

\ind so by theorem~3.32(iv) $\u,\v,\x,\y \apart \0$.

\ind Now $\u+\x \propapart \x$, so by theorem~3.32(x) $\u \propapart \x$,

\ind so $\v \propto -\v \propto -\u \propto \u \propapart \x \propto \y$.

\ind By theorem~3.32(xv) choose a vector $\z \apart \x,\y$ such that $\y
\propto \z$,

\ind and then by part~(i) choose the vector $\w$ such that $\propA\y\z\v\w$,

\ind giving by part~(viii) $\propA\v\w\y\z$.

\ind Then by (1) $\propA{(\v+\y)}{(\w+\z)}\y\z$,

\ind so by part~(vii) $\propA{(\u+\x)}{(\w+\z)}\x\z$,

\ind so by (2) $\propA\u\w\x\z$,

\ind so by parts~(vi,vii) $\propA\u\v\x\y$.

This shows that $\forall\u,\v,\x,\y\ (\propA{(\u+\x)}{(\v+\y)}\x\y \imp
\propA\u\v\x\y)$.

\medbreak

(xi)

Consider any vectors $\u,\v,\x,\y$ such that $\propA\u\v\x\y$.

\ind By part~(x) $\propA{(\u+\x)}{(\v+\y)}\x\y$,

\ind so by part~(viii) $\propA\x\y{(\u+\x)}{(\v+\y)}$,

\ind so by part~(x) $\propA{-\u}{-\v}{(\u+\x)}{(\v+\y)}$,

\ind so by part~(viii) $\propA{(\u+\x)}{(\v+\y)}{-\u}{-\v}$,

\ind so by part~(x) $\propA\x\y{-\u}{-\v}$,

\ind so by part~(viii) $\propA{-\u}{-\v}\x\y$.

This shows that $\forall\u,\v,\x,\y\ (\propA\u\v\x\y \imp
\propA{-\u}{-\v}\x\y)$. \qed }

\theorem 3.34.

\item{(i)} $\forall\u,\v\ (\u \propapart \v \imp \propA\u{-\u}\v{-\v})$

\item{(ii)} $\forall\u,\v,\w,\x,\y,\z\ (\propA\u\v\x\y \and \propA\u\w\x\z
\and \v+\w \apart \0 \imp \propA\u{(\v+\w)}\x{(\y+\z)})$

\item{(iii)} $\forall\u,\v\ (\u\propapart\v \imp
\forall n:\Z^{\ne0}\ \propA\u{(n\u)}\v{(n\v)})$

\item{(iv)} $\forall\u,\v,\x,\y\ \forall m,n:\Z^{\ne0}\ (\propA\u\v\x\y \imp
\propA{(m\u)}{(n\v)}{(m\x)}{(n\y)})$

\indentedlayout{

\proof

(i)

Consider any vectors $\u,\v$ such that $\u \propapart \v$.

\ind By theorem~3.32(iii) $\u,\v \apart \0$,

\ind so by theorem~3.32(ix) $\u \propto -\u$ and $\v \propto -\v$.

\ind By theorem~3.32(vi) $\u \apart \v$,

\ind so by theorem~3.28(iv) $\0 \apart \v-\u$,

\ind so by theorem~3.32(ix) $\v-\u \propto -(\v-\u) = (-\v)-(-\u)$.

\ind Thus $\propA\u{-\u}\v{-\v}$.

This shows that $\forall\u,\v\ (\u \propapart \v \imp \propA\u{-\u}\v{-\v})$.

\medbreak

(ii)

Consider any vectors $\u,\v,\w,\x,\y,\z$ such that $\propA\u\v\x\y$ and
$\propA\u\w\x\z$ and $\v+\w \apart \0$.

\ind Then $\u \propto \v,\w$ and $\x \propto \y,\z$,

\ind so by theorem~3.32(iv) $\u,\v,\w,\x,\y,\z \apart \0$.

\ind By theorem~3.33(vi) $\propA\v\u\y\x$,

\ind so by theorem~3.33(vii) $\propA\v\w\y\z$.

\ind Also $\w \propto \u \propapart \x \propto \z$,

\ind so by part~(i) $\propA\w{-\w}\z{-\z}$,

\ind so by theorem~3.33(vii) $\propA\v{-\w}\y{-\z}$.

\ind Since $\v+\w \apart \0$ theorem~3.28(iv) gives $\v \apart -\w$,

\ind so by theorem~3.33(iii) $\y \apart -\z$,

\ind so by theorem~3.28(iv) $\y+\z \apart \0$.

\ind Then by theorem~3.32(xii) $\u \propto \v+\w$ and $\x \propto \y+\z$.

\ind We already have $\u \propapart \x$.

\ind Also $\x-\u \propto \y-\v,\z-\w$,

\ind and $\v+\w \propto \u \propapart \x \propto \y+\z$,

\ind so by theorem~3.32(v,vi) $\v+\w \propapart \y+\z$, so $\v+\w \apart \y+\z$,

\ind so by theorem~3.28(iv) $\0 \apart (\y+\z)-(\v+\w)$,

\ind so by theorem~3.32(xii) $\x-\u \propto (\y-\v)+(\z-\w) =
(\y+\z)-(\v+\w)$.

\ind Thus $\propA\u{(\v+\w)}\x{(\y+\z)}$.

This shows that $\forall\u,\v,\w,\x,\y,\z\ (\propA\u\v\x\y \and \propA\u\w\x\z
\and \v+\w \apart \0 \imp \propA\u{(\v+\w)}\x{(\y+\z)})$.

\medbreak

(iii)

Consider any vectors $\u,\v$ such that $\u \propapart \v$.

\ind By theorem~3.32(iii) $\u,\v \apart \0$,

\ind so by theorem~3.29(vii,ii) $\forall n:\Z^+\ n\u \apart n\0 = \0$
and $\forall n:\Z^+\ n\v \apart \0$.

\ind By theorem~3.33(v) $\propA\u\u\v\v$,

\ind so, by part~(ii) and induction on $n$, $\forall n:\Z^+\
\propA\u{(n\u)}\v{(n\v)}$.

This shows that $\forall\u,\v\ (\u\propapart\v \imp \forall n:\Z^+\
\propA\u{(n\u)}\v{(n\v)})$.

Consider any vectors $\u,\v$ such that $\u\propapart\v$, and any $n:\Z^+$.

\ind Then $(-n)\u \equiv n(-\u)$ and $(-n)\v \equiv n(-\v)$.

\ind By theorem~3.32(iii) $\u,\v \apart \0$, so by theorem~3.32(ix) $-\u
\propto \u \propapart \v \propto -\v$.

\ind By part~(i) $\propA\u{-\u}\v{-\v}$,

\ind and by what has just been proved
$\propA{-\u}{n(-\u)}{-\v}{n(-\v)}$,

\ind so by theorem~3.33(vii) $\propA\u{n(-\u)}\v{n(-\v)}$,

\ind i.e., $\propA\u{(-n)\u}\v{(-n)\v}$.

This shows that $\forall \u,\v\ (\u\propapart\v \imp \forall n:\Z^+\
\propA\u{(-n)\u}\v{(-n)\v})$.

Thus $\forall\u,\v\ (\u\propapart\v \imp \forall n:\Z^{\ne0}\
\propA\u{(n\u)}\v{(n\v)})$.

\medbreak

(iv)

Consider any vectors $\u,\v,\x,\y$ such that $\propA\u\v\x\y$, and any nonzero
integers $m,n$.

\ind By theorem~3.33(ii) $\u,\v,\x,\y \apart \0$;

\ind also $\u \propapart \x$ and $\v \propto \u \propapart \x \propto \y$;

\ind so by part~(iii) $\propA\u{(m\u)}\x{(m\x)}$ and
$\propA\v{(n\v)}\y{(n\y)}$,

\ind so by theorem~3.33(vi) $\propA{(m\u)}\u{(m\x)}\x$,

\ind so by theorem~3.33(vii)
$\propA{(m\u)}{(n\v)}{(m\x)}{(n\y)}$.

This shows that $\forall\u,\v,\x,\y\ \forall m,n:\Z^{\ne0}\ (\propA\u\v\x\y \imp
\propA{(m\u)}{(n\v)}{(m\x)}{(n\y)})$. \qed }

\medbreak\f
Now we are ready to define our full concept of proportionality of vectors,
without the restriction $\u \propapart \x$.

\defn For any vectors $\u,\v,\x,\y$, define
$$ \propB\u\v\x\y \iff \exists \w,\z\ (\propA\u\v\w\z \and \propA\w\z\x\y). $$

\theorem 3.35.

\item{(i)} $\forall\u,\v,\x\ (\u \propto \v \and \x \apart \0 \imp \exists!\y\
\propB\u\v\x\y)$

\item{(ii)} $\forall\u,\v,\x,\y\ (\propB\u\v\x\y \imp \u \propto \v
\and \x \propto \y \and \u,\v,\x,\y \apart \0)$

\item{(iii)} $\forall\u,\v,\x,\y\ (\propB\u\v\x\y \imp (\u \apart \v \iff \x
\apart \y))$

\item{(iv)} $\forall\u,\v,\x,\y\ (\propB\u\v\x\y \imp (\u \apart \x \iff \v
\apart \y))$

\item{(v)} $\forall\u,\v,\x,\y\ (\propB\u\v\x\y \imp (\u \isosense \v \iff \x
\isosense \y))$

\item{(vi)} $\forall\u,\v\ (\u,\v\apart\0 \imp \propB\u\u\v\v)$

\item{(vii)} $\forall\u,\v,\x,\y\ (\propB\u\v\x\y \imp \propB\v\u\y\x)$

\item{(viii)} $\forall\u,\v,\w,\x,\y,\z\ (\propB\u\v\x\y \and \propB\v\w\y\z
\imp \propB\u\w\x\z)$

\item{(ix)} $\forall\u,\v\ (\u \propto \v \imp \propB\u\v\u\v)$

\item{(x)} $\forall\u,\v,\x,\y\ (\propB\u\v\x\y \imp \propB\x\y\u\v)$

\item{(xi)} $\forall\u,\v,\w,\x,\y,\z\ (\propB\u\v\w\x \and \propB\w\x\y\z
\imp \propB\u\v\y\z)$

\item{(xii)} $\forall\u,\v,\x,\y\ (\propA\u\v\x\y \iff \u \propapart \x \and
\propB\u\v\x\y)$

\item{(xiii)} $\forall\u,\v,\x,\y\ (\propB\u\v\x\y \imp \propB{-\u}{-\v}\x\y)$

\item{(xiv)} $\forall\u,\v,\x,\y\ (\u+\x \apart \0 \and \propB\u\v\x\y \iff
\u \apart \0 \and \propB{(\u+\x)}{(\v+\y)}\x\y)$

\item{(xv)} $\forall\u,\v,\x,\y\ (\u,\v,\x \apart \0 \imp (\propB\u\v\x\y \iff
\NOT(\u \propapart \v \OR \exists\y'\ (\y \apart \y' \and \propB\u\v\x{\y'}))))$

\medskip\f
(Note that part~(xv) shows that $\propB\u\v\x\y$ is a negative statement, for
positive vectors, and hence can be proved using the excluded middle, as in
theorem~0.1.)

\indentedlayout{

\proof

(i)

Consider any vectors $\u,\v,\x$ such that $\u \propto \v$ and $\x \apart \0$.

\ind By theorem~3.32(iv) $\u \apart \0$,

\ind so by theorem~3.32(xiv) choose a vector $\w \propapart \u,\x$.

\ind By theorem~3.33(i) choose the vector $\z$ such that $\propA\u\v\w\z$.

\ind Then $\w\propto\z$,

\ind so by theorem~3.33(i) choose the vector $\y$ such that $\propA\w\z\x\y$.

\ind This gives $\propB\u\v\x\y$.

\ind Thus $\exists\y\ \propB\u\v\x\y$.

\ind Consider any vectors $\y_1,\y_2$ such that $\propB\u\v\x{\y_1}$ and
$\propB\u\v\x{\y_2}$.

\iind Choose vectors $\w_1,\z_1$ such that $\propA\u\v{\w_1}{\z_1}$ and
$\propA{\w_1}{\z_1}\x{\y_1}$,

\iind and choose vectors $\w_2,\z_2$ such that $\propA\u\v{\w_2}{\z_2}$ and
$\propA{\w_2}{\z_2}\x{\y_2}$.

\iind By theorem~3.33(ii) $\w_1,\w_2 \apart \0$,

\iind so by theorem~3.32(xiv) choose a vector $\w' \propapart \u,\x,\w_1,\w_2$.

\iind By theorem~3.33(i) choose the vector $\z'$ such that
$\propA\u\v{\w'}{\z'}$.

\iind Then $\w' \propto \z'$ and by theorem~3.33(viii) $\propA{\w'}{\z'}\u\v$,

\iind so, since $\propA\u\v{\w_1}{\z_1}$ and $\w' \propapart \w_1$,
theorem~3.33(ix) gives $\propA{\w'}{\z'}{\w_1}{\z_1}$,

\iind so, since $\propA{\w_1}{\z_1}\x{\y_1}$ and $\w' \propapart \x$,
theorem~3.33(ix) gives $\propA{\w'}{\z'}\x{\y_1}$.

\iind On the other hand, since $\propA{\w'}{\z'}\u\v$ and
$\propA\u\v{\w_2}{\z_2}$ and $\w' \propapart \w_2$, theorem~3.33(ix) gives
$\propA{\w'}{\z'}{\w_2}{\z_2}$,

\iind so, since $\propA{\w_2}{\z_2}\x{\y_2}$ and $\w' \propapart \x$,
theorem~3.33(ix) gives $\propA{\w'}{\z'}\x{\y_2}$.

\iind Hence by theorem~3.33(i) $\y_1 = \y_2$.

\ind Thus shows that $\exists^{\le1}\y\ \propB\u\v\x\y$.

\ind Thus $\exists!\y\ \propB\u\v\x\y$.

This shows that $\forall\u,\v,\x\ (\u \propto \v \and \x \apart \0 \imp
\exists!\y\ \propB\u\v\x\y)$.

\medbreak

(ii) follows immediately from theorem~3.33(ii).

\medbreak

(iii)

Consider any vectors $\u,\v,\x,\y$ such that $\propB\u\v\x\y$.

\ind Choose vectors $\w,\z$ such that $\propA\u\v\w\z$ and $\propA\w\z\x\y$.

\ind By theorem~3.33(iii) $\u \apart \v \iff \w \apart \z \iff \x \apart \y$.

This shows that $\forall\u,\v,\x,\y\ (\propB\u\v\x\y \imp (\u \apart \v \iff \x
\apart \y))$.

\medbreak

(iv)

Consider any vectors $\u,\v,\x,\y$ such that $\propB\u\v\x\y$.

\ind Suppose $\u \apart \x$.

\iind Choose vectors $\w,\z$ such that $\propA\u\v\w\z$ and $\propA\w\z\x\y$.

\iind Then $\u \propapart \w$,

\iind so choose contralinear points $o,a,e$ such that $\u = \vec oa$ and
$\w = \vec oe$.

\iind Also choose the points $b,c,d,f$ such that $\v = \vec ob$ and $\x = \vec
oc$ and $\y = \vec od$ and $\z = \vec of$.

\iind Now $oa \meets_a ae$,

\iind and by theorem~3.26(ix) $a \apart c$,

\iind so $c \out oa \OR c \out ae$.

\iind Suppose $c \out oa$.

\iiind Now $\u \propto \v$ and $\x \propto \y$,

\iiind so $o \apart b,c,d$ and $ob = oa \apart oc = od$,

\iiind so the points $o,b,d$ are contralinear,

\iiind so $b \apart d$.

\iind This shows that $c \out oa \imp b \apart d$.

\iind Suppose $c \out ae$.

\iiind Then the points $a,c,e$ are contralinear,

\iiind so $\vec fd = \vec od - \vec of = \y - \z \propto \x - \w = \vec oc -
\vec oe = \vec ec \propapart \vec ea = \vec oa - \vec oe = \u - \w \propto \v
- \z = \vec ob - \vec of = \vec fb$,

\iiind so the points $f,b,d$ are contralinear,

\iiind so $b \apart d$.

\iind This shows that $c \out ae \imp b \apart d$.

\iind Thus in both cases $b \apart d$,

\iind so by theorem~3.26(ix) $\v \apart \y$.

\ind This shows that $\u \apart \x \imp \v \apart \y$.

\ind The converse is similar.

This shows that $\forall\u,\v,\x,\y\ (\propB\u\v\x\y \imp (\u \apart \x \iff \v
\apart \y))$.

\medbreak

(v)

Consider any vectors $\u,\v,\x,\y$ such that $\propB\u\v\x\y$.

\ind Choose vectors $\w,\z$ such that $\propA\u\v\w\z$ and $\propA\w\z\x\y$.

\ind By theorem~3.33(iv) $\u \isosense \v \iff \w \isosense \z \iff \x
\isosense \y$.

This shows that $\forall\u,\v,\x,\y\ (\propB\u\v\x\y \imp (\u \isosense \v \iff
\x \isosense \y))$.

\medbreak

(vi)

Consider any positive vectors $\u,\v$.

\ind By theorem~3.32(xiv) choose a vector $\w \propapart \u,\v$.

\ind Then by theorem~3.33(v) $\propA\u\u\w\w$ and $\propA\w\w\v\v$,

\ind so $\propB\u\u\v\v$.

This shows that $\forall\u,\v\ (\u,\v\apart\0 \imp \propB\u\u\v\v)$.

\medbreak

(vii) follows immediately from theorem~3.33(vi).

\medbreak

(viii)

Consider any vectors $\u,\v,\w,\x,\y,\z$ such that $\propB\u\v\x\y$ and
$\propB\v\w\y\z$.

\ind Choose vectors $\u',\v'$ such that $\propA\u\v{\u'}{\v'}$~(1) and
$\propA{\u'}{\v'}\x\y$~(2),

\ind and choose vectors $\v'',\w''$ such that $\propA\v\w{\v''}{\w''}$~(3) and
$\propA{\v''}{\w''}\y\z$~(4).

\ind Then $\u \propto \v$ and $\v \propto \w$, and by theorem~3.33(ii)
$\v,\v',\v'',\y \apart \0$,

\ind so by theorem~3.32(xiv) choose a vector $\v^* \propapart \v,\v',\v'',\y$.

\ind By theorem~3.33(i) choose the vector $\u^*$ such that
$\propA\v\u{\v^*}{\u^*}$~(5)

\ind and choose the vector $\w^*$ such that $\propA\v\w{\v^*}{\w^*}$~(6).

\ind By (5) and theorem~3.33(vi), $\propA\u\v{\u^*}{\v^*}$,

\ind so by (6) and theorem~3.33(vii) $\propA\u\w{\u^*}{\w^*}$.~(7)

\ind On the other hand, by (5) and theorem~3.33(viii), $\propA{\v^*}{\u^*}\v\u$,

\ind and, by (1), (2) and theorem~3.33(vi), $\propA\v\u{\v'}{\u'}$ and
$\propA{\v'}{\u'}\y\x$,

\ind so, applying theorem~3.33(ix) twice, $\propA{\v^*}{\u^*}{\v'}{\u'}$ and
then $\propA{\v^*}{\u^*}\y\x$,

\ind so by theorem~3.33(vi) $\propA{\u^*}{\v^*}\x\y$.~(8)

\ind By (6) and theorem~3.33(viii), $\propA{\v^*}{\w^*}\v\w$,

\ind so, applying theorem~3.33(ix) twice with (3) and (4),
$\propA{\v^*}{\w^*}{\v''}{\w''}$ and then $\propA{\v^*}{\w^*}\y\z$,

\ind so, by (8) and theorem~3.33(vii) $\propA{\u^*}{\w^*}\x\z$.

\ind With (7) this gives $\propB\u\w\x\z$.

This shows that $\forall\u,\v,\w,\x,\y,\z\ (\propB\u\v\x\y \and \propB\v\w\y\z
\imp \propB\u\w\x\z)$.

\medbreak

(ix)

Consider any vectors $\u,\v$ such that $\u \propto \v$.

\ind By theorem~3.32(iv) $\u,\v \apart \0$,

\ind so by theorem~3.32(xiv) choose a vector $\w \propapart \u,\v$.

\ind By theorem~3.33(i) choose the vector $\z$ such that $\propA\u\v\w\z$.

\ind Then by theorem~3.33(viii) $\propA\w\z\u\v$.

\ind Thus $\propB\u\v\u\v$.

This shows that $\forall\u,\v\ (\u \propto \v \imp \propB\u\v\u\v)$.

\medbreak

(x) is immediate from theorem~3.33(viii).

\medbreak

(xi)

Consider any vectors $\u,\v,\w,\x,\y,\z$ such that $\propB\u\v\w\x$ and
$\propB\w\x\y\z$.

\ind Choose vectors $\u',\v'$ such that $\propA\u\v{\u'}{\v'}$ and
$\propA{\u'}{\v'}\w\x$,

\ind and choose vectors $\w',\x'$ such that $\propA\w\x{\w'}{\x'}$ and
$\propA{\w'}{\x'}\y\z$.

\ind Then $\u,\u',\w,\w',\y \apart \0$ and $\y\propto\z$.

\ind By theorem~3.32(xiv) choose a vector $\y' \propapart \u,\u',\w,\w',\y$.

\ind By theorem~3.33(i) choose the vector $\z'$ such that
$\propA\y\z{\y'}{\z'}$.

\ind Then, applying theorem~3.33(ix) repeatedly, $\propA{\w'}{\x'}{\y'}{\z'}$,

\ind so $\propA\w\x{\y'}{\z'}$,

\ind so $\propA{\u'}{\v'}{\y'}{\z'}$,

\ind so $\propA\u\v{\y'}{\z'}$.

\ind By theorem~3.33(viii) $\propA{\y'}{\z'}\y\z$.

\ind This gives $\propB\u\v\y\z$.

This shows that $\forall\u,\v,\w,\x,\y,\z\ (\propB\u\v\w\x \and \propB\w\x\y\z
\imp \propB\u\v\y\z)$.

\medbreak

(xii)

Consider any vectors $\u,\v,\x,\y$.

\ind Suppose $\propA\u\v\x\y$.

\iind Then $\u,\x \apart \0$ and $\u \propto \v$ and $\u \propapart \x$.

\iind By theorem~3.32(xiv) choose a vector $\w \propapart \u,\x$.

\iind By theorem~3.33(i) choose the vector $\z$ such that $\propA\u\v\w\z$.

\iind Then by theorem~3.33(viii) $\propA\w\z\u\v$,

\iind so by theorem~3.33(ix) $\propA\w\z\x\y$.

\iind This gives $\propB\u\v\x\y$.

\ind This shows that $\propA\u\v\x\y \imp \u \propapart \x \and \propB\u\v\x\y$.

\ind Conversely suppose $\u \propapart \x$ and $\propB\u\v\x\y$.

\iind Choose vectors $\w,\z$ such that $\propA\u\v\w\z$ and $\propA\w\z\x\y$.

\iind Then by theorem~3.33(ix) $\propA\u\v\x\y$.

\ind This shows that $\u \propapart \x \and \propB\u\v\x\y \imp \propA\u\v\x\y$.

This shows that $\forall\u,\v,\x,\y\ (\propA\u\v\x\y \iff \u \propapart \x \and
\propB\u\v\x\y)$.

\medbreak

(xiii)

Consider any vectors $\u,\v,\x,\y$ such that $\propB\u\v\x\y$.

\ind Choose vectors $\w,\z$ such that $\propA\u\v\w\z$ and $\propA\w\z\x\y$.

\ind By theorem~3.33(xi) $\propA{-\u}{-\v}\w\z$,

\ind so $\propB{-\u}{-\v}\x\y$.

This shows that $\forall\u,\v,\x,\y\ (\propB\u\v\x\y \imp
\propB{-\u}{-\v}\x\y)$.

\medbreak

(xiv)

Consider any vectors $\u,\v,\x,\y$ such that $\u+\x \apart \0$ and
$\propB\u\v\x\y$.

\ind Choose vectors $\w,\z$ such that $\propA\u\v\w\z$ and $\propA\w\z\x\y$.

\ind Then $\u \propapart \w$,

\ind so by theorem~3.32(x) $\u \propapart \u+\w$,

\ind so by theorem~3.32(iii) $\u,\u+\w \apart \0$,

\ind and by theorem~3.32(vi) $\u \propapart \u+\x \OR \u+\x \propapart \u+\w$.

\ind Suppose $\u \propapart \u+\x$.

\iind Then by theorem~3.32(x) $\u \propapart \x$,

\iind so by part~(xii) $\propA\u\v\x\y$,

\iind so by theorem~3.33(x) $\propA{(\u+\x)}{(\v+\y)}\x\y$,

\iind so by part~(xii) $\propB{(\u+\x)}{(\v+\y)}\x\y$.

\ind This shows that $\u \propapart \u+\x \imp \propB{(\u+\x)}{(\v+\y)}\x\y$.

\ind Suppose $\u+\x \propapart \u+\w$.

\iind Then by theorem~3.32(x) $\x-\w \propapart \u+\w$.

\iind Now, from $\propA\u\v\w\z$ theorem~3.33(x) gives
$\propA{(\u+\w)}{(\v+\z)}\w\z$.~(1)

\iind From $\propA\w\z\x\y$ theorem~3.33(x) gives
$\propA\w\z{(\x-\w)}{(\y-\z)}$.~(2)

\iind So since $\x-\w \propapart \u+\w$, from (1) and (2) theorem~3.33(ix) gives
$\propA{(\u+\w)}{(\v+\z)}{(\x-\w)}{(\y-\z)}$,

\iind so by theorem~3.33(x) $\propA{(\u+\x)}{(\v+\y)}{(\x-\w)}{(\y-\z)}$,

\iind and with (2) this gives $\propB{(\u+\x)}{(\v+\y)}\w\z$.

\iind Since $\propA\w\z\x\y$ part~(xii) gives $\propB\w\z\x\y$.

\iind Hence, from the last two lines, part~(xi) gives
$\propB{(\u+\x)}{(\v+\y)}\x\y$.

\ind This shows that $\u+\x \propapart \u+\w \imp \propB{(\u+\x)}{(\v+\y)}\x\y$.

\ind Thus in both cases $\propB{(\u+\x)}{(\v+\y)}\x\y$.

This shows that $\forall\u,\v,\x,\y\ (\u+\x \apart \0 \and \propB\u\v\x\y \imp
\u \apart \0 \and \propB{(\u+\x)}{(\v+\y)}\x\y)$.

Conversely consider any vectors $\u,\v,\x,\y$ such that $\u \apart \0$ and
\newline $\propB{(\u+\x)}{(\v+\y)}\x\y$.

\ind By parts~(x,xiii) $\propB{(\u+\x)}{(\v+\y)}{-\x}{-\y}$,

\ind so by what has just been proved $\u+\x \apart \0$ and
$\propB\u\v{-\x}{-\y}$,

\ind so by parts~(x,xiii) $\propB\u\v\x\y$.

This shows that $\forall\u,\v,\x,\y\ (\u \apart \0 \and
\propB{(\u+\x)}{(\v+\y)}\x\y \imp \u+\x \apart \0 \and \propB\u\v\x\y)$.

This proves part~(xiv) in both directions.

\medbreak

(xv)

Consider any vectors $\u,\v,\x,\y$ such that $\u,\v,\x \apart \0$.

\ind Suppose $\propB\u\v\x\y$.

\iind By part~(ii) $\u \propto \v$,

\iind so by theorem~3.32(v) $\NOT\, \u \propapart \v$.

\iind Suppose $\exists\y'\ (\y \apart \y' \and \propB\u\v\x{\y'})$.

\iiind Choose such a vector $\y'$.

\iiind By part~(i) $\y = \y'$,

\iiind which is a contradiction.

\iind This shows that $\NOT \exists\y'\ (\y \apart \y' \and
\propB\u\v\x{\y'})$.

\ind This shows that $\propB\u\v\x\y \imp \NOT(\u \propapart \v \OR \exists\y'\
(\y \apart \y' \and \propB\u\v\x{\y'}))$.

\ind Conversely suppose $\NOT(\u \propapart \v \OR \exists\y'\ (\y \apart \y'
\and \propB\u\v\x{\y'}))$.

\iind Then $\NOT\, \u \propapart \v$,

\iind so by theorem~3.32(v) $\u \propto \v$,

\iind so by part~(i) choose the vector $\y'$ such that $\propB\u\v\x{\y'}$.

\iind By hypothesis we cannot have $\y \apart \y'$,

\iind so $\y = \y'$,

\iind so $\propB\u\v\x\y$.

\ind This shows that $\NOT(\u \propapart \v \OR \exists\y'\ (\y \apart \y' \and
\propB\u\v\x{\y'})) \imp \propB\u\v\x\y$.

This shows that $\forall\u,\v,\x,\y\ (\u,\v,\x \apart \0 \imp (\propB\u\v\x\y
\iff \NOT(\u \propapart \v \OR \exists\y'\ (\y \apart \y' \and
\propB\u\v\x{\y'}))))$. \qed }

\theorem 3.36.

\item{(i)} $\forall\u,\v\!\apart\!\0\ \propB\u{-\u}\v{-\v}$

\item{(ii)} $\forall\u,\v,\w,\x,\y,\z\ (\propB\u\v\x\y \and \propB\u\w\x\z
\and \v+\w \apart \0 \imp \propB\u{(\v+\w)}\x{(\y+\z)})$

\item{(iii)} $\forall\u,\v,\w,\x,\y,\z\ (\propB\v\u\y\x \and \propB\w\u\z\x
\and \v+\w \apart \0 \imp \propB{(\v+\w)}\u{(\y+\z)}\x)$

\item{(iv)} $\forall\u,\v\!\apart\!\0\ \forall n:\Z^{\ne0}\
\propB\u{(n\u)}\v{(n\v)}$

\item{(v)} $\forall\u,\v,\x,\y\ \forall m,n:\Z^{\ne0}\ (\propB\u\v\x\y \imp
\propB{(m\u)}{(n\v)}{(m\x)}{(n\y)})$

\item{(vi)}$\forall\u,\v\ (\u \propto \v \imp \forall m,n:\Z^{\ne0}\
\propB{(m\u)}{(m\v)}{(n\u)}{(n\v)})$

\indentedlayout{

\proof

(i)

Consider any positive vectors $\u,\v$.

\ind By theorem~3.32(xiv) choose a vector $\w \propapart \u,\v$.

\ind Then by theorem~3.34(i) $\propA\u{-\u}\w{-\w}$ and $\propA\w{-\w}\v{-\v}$,

\ind giving $\propB\u{-\u}\v{-\v}$.

This shows that $\forall\u,\v\!\apart\!\0\ \propB\u{-\u}\v{-\v}$.

\medbreak

(ii)

Consider any vectors $\u,\v,\w,\x,\y,\z$ such that $\propB\u\v\x\y$ and
$\propB\u\w\x\z$ and $\v+\w \apart \0$.

\ind Choose vectors $\u',\v'$ such that $\propA\u\v{\u'}{\v'}$~(1) and
$\propA{\u'}{\v'}\x\y$,~(2)

\ind and choose vectors $\u'',\w''$ such that $\propA\u\w{\u''}{\w''}$~(3) and
$\propA{\u''}{\w''}\x\z$.~(4)

\ind Then $\u \propto \v,\w$ and by theorem~3.33(ii) $\u,\u',\u'',\x \apart
\0$,

\ind so by theorem~3.32(xiv) choose a vector $\u^* \propapart \u,\u',\u'',\x$.

\ind Then by theorem~3.33(i) choose the vector $\v^*$ such that
$\propA\u\v{\u^*}{\v^*}$,~(5)

\ind and choose the vector $\w^*$ such that $\propA\u\w{\u^*}{\w^*}$.~(6)

\ind Then by theorem~3.34(ii) $\propA\u{(\v+\w)}{\u^*}{(\v^*+\w^*)},~(7)$

\ind so by theorem~3.33(ii) $\v^*+\w^* \apart \0$.

\ind By (5) and theorem~3.33(viii), $\propA{\u^*}{\v^*}\u\v$,

\ind so, by (1) and theorem~3.33(ix), $\propA{\u^*}{\v^*}{\u'}{\v'}$,

\ind so, by (2) and theorem~3.33(ix), $\propA{\u^*}{\v^*}\x\y$.

\ind Similarly we show $\propA{\u^*}{\w^*}\x\z$.

\ind Then by theorem~3.34(ii) $\propA{\u^*}{(\v^*+\w^*)}\x{(\y+\z)}$.

\ind With (7) this gives $\propB\u{(\v+\w)}{\x}{(\y+\z)}$.

This shows that $\forall\u,\v,\w,\x,\y,\z\ (\propB\u\v\x\y \and \propB\u\w\x\z
\and \v+\w \apart \0 \imp \propB\u{(\v+\w)}\x{(\y+\z)})$.

\medbreak

(iii) follows immediately from part~(ii) and theorem~3.35(vii).

\medbreak

(iv)

Consider any positive vectors $\u,\v$ and any nonzero integer $n$.

\ind By theorem~3.32(xiv) choose a vector $\w \propapart \u,\v$.

\ind By theorem~3.34(iii) $\propA\u{(n\u)}\w{(n\w)}$ and
$\propA\w{(n\w)}\v{(n\v)}$,

\ind giving $\propB\u{(n\u)}\v{(n\v)}$.

This shows that $\forall\u,\v\!\apart\!\0\ \forall n:\Z^{\ne0}\
\propB\u{(n\u)}\v{(n\v)}$.

\medbreak

(v)

Consider any vectors $\u,\v,\x,\y$ and any nonzero integers $m,n$ such that
$\propB\u\v\x\y$.

\ind By theorem~3.35(ii) $\u,\v,\x,\y\apart\0$,

\ind so by part~(iv) $\propB\u{(m\u)}\x{(m\x)}$ and
$\propB\v{(n\v)}\y{(n\y)}$,

\ind so by theorem~3.35(vii) $\propB{(m\u)}\u{(m\x)}\x$,

\ind so by theorem~3.35(viii)
$\propB{(m\u)}{(n\v)}{(m\x)}{(n\y)}$.

This shows that $\forall\u,\v,\x,\y\ \forall m,n:\Z^{\ne0}\ (\propB\u\v\x\y \imp
\propB{(m\u)}{(n\v)}{(m\x)}{(n\y)})$.

\medbreak

(vi)

Consider any vectors $\u,\v$ such that $\u \propto \v$, and any nonzero integers
$m,n$.

\ind By theorem~3.32(iv) $\u \apart \0$,

\ind so by theorem~3.29(ii,vii) $\forall n:\Z^+\ n \u \apart \0$.

\ind By theorem~3.35(ix) $\propB\u\v\u\v$,

\ind so, by theorem~3.35(xiv) and induction, $\forall n:\Z^+\
\propB{(n\u)}{(n\v)}\u\v$,

\ind so by theorem~3.35(xiii) $\forall n:\Z^+\
\propB{(-n\u)}{(-n\v)}\u\v$.

\ind Thus $\forall n:\Z^{\ne0}\ \propB{(n\u)}{(n\v)}\u\v$.

\ind Hence by theorem~3.35(x,xi) $\forall m,n:\Z^{\ne0}\
\propB{(m\u)}{(m\v)}{(n\u)}{(n\v)}$.

This shows that $\forall\u,\v\ (\u \propto \v \imp \forall m,n:\Z^{\ne0}\
\propB{(m\u)}{(m\v)}{(n\u)}{(n\v)})$. \qed }

\theorem 3.37.

\item{(i)} $\forall o,a,b,c,d\ (o,a,c \cl \and a \sim_o b \and c \sim_o
d \imp (\propB{\vec oa}{\vec ob}{\vec oc}{\vec od} \iff {ac \preparallel bd}))$

\item{(ii)} $\forall o,a,b,c,d\ (o,a,c \cl \and \B(a,o,b) \and \B(c,o,d)
\imp (\propB{\vec oa}{\vec ob}{\vec oc}{\vec od} \iff {ac \preparallel bd}))$

\item{(iii)} $\forall^\# l,m\ \forall o \from l,m\ \forall a,b \from l\ \forall
c,d \from m\ (o \apart a,b,c,d \imp (\propB{\vec oa}{\vec ob}{\vec oc}{\vec od}
\iff ac \preparallel bd))$

\item{(iv)} $\forall n_1,n_2,l,m\ \forall o\from l,m\ \forall a,b \from l\
\forall c,d \from m\ (o \apart a,b,c,d \and a,c \in n_1 \and b,d \in n_2 \and
n_1 \preparallel n_2 \and l \apart n_1 \imp \propB{\vec oa}{\vec ob}{\vec
oc}{\vec od})$

\item{(v)} $\forall P,Q\ \forall l,m\ \forall o\from l,m\ \forall a,b \from l\
\forall c,d \from m\ (o \apart a,b,c,d \and a,c \in P \and b,d\in Q
\and P \preparallel Q \and l \liesout P \imp \propB{\vec oa}{\vec ob}{\vec
oc}{\vec od})$

\item{(vi)} $\forall P,Q,R,S\ \forall l,l'\ \forall a,b,c,d \from l\ \forall
a',b',c',d' \from l'\ (a,a' \in P \and b,b' \in Q \and c,c' \in R \and d,d' \in
S \and a \apart b \and c \apart d \and l \liesout P \and P \preparallel Q,R,S
\imp \propB{\vec ab}{\vec cd}{\vec{a'}{b'}}{\vec{c'}{d'}})$

\item{(vii)} $\forall^\# l,m\ \forall o\from l,m\ \forall a,b\from l\ \forall
c,d\from m\ (o \apart a,b \and ac \preparallel bd \imp \propB{\vec oa}{\vec
ob}{\vec ac}{\vec bd})$

\indentedlayout{

\proof

(i)

Consider any points $o,a,b,c,d$ such that $o,a,c$ are contralinear and $a \sim_o
b$ and $c \sim_o d$.

\ind Then $c \out oa = ob$, so $b \out oc=od$,

\ind so $\apart\!(o,a,c)$ and $\apart\!(o,b,d)$.

\ind Also $\vec oa \propto \vec ob$ and $\vec oc \propto \vec od$ and
$\vec oa \propapart \vec oc$,

\ind so $\propB{\vec oa}{\vec ob}{\vec oc}{\vec od}
\iff \propA{\vec oa}{\vec ob}{\vec oc}{\vec od}
\iff \vec oc - \vec oa \propto \vec od - \vec ob
\iff \vec ac \propto \vec bd \iff ac \preparallel bd$.

This shows that $\forall o,a,b,c,d\ (o,a,c \cl \and a \sim_o b \and c \sim_o d
\imp (\propB{\vec oa}{\vec ob}{\vec oc}{\vec od} \iff {ac \preparallel bd}))$.

\medbreak

(ii)

Consider any points $o,a,b,c,d$ such that $o,a,c$ are contralinear and
$\B(a,o,b)$ and $\B(c,o,d)$.

\ind By theorem~3.25(i) choose the points $a',c'$ such that $\vec ao = \vec
o{a'}$ and $\vec co = \vec o{c'}$.

\ind Thus $\vec o{a'} = -\vec oa$ and $\vec o{c'} = -\vec oc$,

\ind But $o \apart a,c$, so by theorem~3.25(x) $\vec ao =_2 \vec
o{a'}$ and $\vec co =_2 \vec o{c'}$,

\ind so by theorem~3.24(xv) $\B(a,o,a')$ and $\B(c,o,c')$,

\ind so $a' \sim_o b$ and $c' \sim_o d$.

\ind Also $\vec ac = \vec oc - \vec oa = \vec{c'}o - \vec{a'}o = \vec{c'}{a'}$,

\ind so by theorem~3.32(vii) $\vec ac \propto \vec{c'}{a'}$,

\ind so $ac \preparallel c'a'$.

\ind Then
$$\eqqalign\quad{
\propB{\vec oa}{\vec ob}{\vec oc}{\vec od}
&\iff \propB{\vec o{a'}}{\vec ob}{\vec o{c'}}{\vec od}
&\text{by theorem~3.36(v)} \cr
&\iff a'c' \preparallel bc &\text{by part~(i)} \cr
&\iff ac \preparallel bc. &\cr
}$$

This shows that $\forall o,a,b,c,d\ (o,a,c \cl \and \B(a,o,b) \and \B(c,o,d)
\imp (\propB{\vec oa}{\vec ob}{\vec oc}{\vec od} \iff {ac \preparallel bd}))$.

\medbreak

(iii)

Consider any separate lines $l,m$, any point $o \from l,m$, any points $a,b
\from l$, and any points $c,d \from m$, such that $o \apart a,b,c,d$.

\ind Then $l \meets_o m$,

\ind so $c,d \out l = oa$,

\ind so $o,a,c$ are contralinear and $a,b \apart c,d$.

\ind Also $a \sim_{ol} b \OR a \simapart_{ol} b$ and $c \sim_{om} d \OR c
\simapart_{om} d$,

\ind i.e., $a \sim_o b \OR \B(a,o,b)$ and $c \sim_o d \OR \B(c,o,d)$.

\ind Suppose $\propB{\vec oa}{\vec ob}{\vec oc}{\vec od}$.

\iind By theorem~3.35(v) $a \sim_o b \iff \vec oa \isosense \vec ob \iff \vec
oc \isosense \vec od \iff c \sim_o d$.

\iind So $(a \sim_o b \and c \sim_o d) \OR (\B(a,o,b) \and \B(c,o,d))$.

\iind By parts~(i,ii) both disjuncts imply $ac \preparallel bd$.

\ind This shows that $\propB{\vec oa}{\vec ob}{\vec oc}{\vec od} \imp
ac \preparallel bd$.

\ind Conversely suppose $ac \preparallel bd$.

\iind Define the plane $P$ such that $l,m \liesin P$.

\iind Then $o,a,b,c,d \in P$.

\iind Since $d \out l$ we have $l \apart bd$,

\iind so by theorem~3.10(v,vi) $a \sim_o b \imp c \sim_o d$ and $\B(a,o,b) \imp
\B(c,o,d)$,

\iind so by parts~(i,ii) both $a \sim_o b$ and $\B(a,o,b)$ imply $\propB{\vec
oa}{\vec ob}{\vec oc}{\vec od}$.

\iind So $\propB{\vec oa}{\vec ob}{\vec oc}{\vec od}$ holds.

\ind This shows that $ac \preparallel bd \imp \propB{\vec oa}{\vec ob}{\vec
oc}{\vec od}$.

This shows that $\forall^\# l,m\ \forall o \from l,m\ \forall a,b \from l\
\forall c,d \from m\ (o \apart a,b,c,d \imp (\propB{\vec oa}{\vec ob}{\vec
oc}{\vec od} \iff ac \preparallel bd))$.

\medbreak

(iv)

Consider any lines $n_1,n_2,l,m$ and any points $o\from l,m$ and $a,b \from l$
and $c,d \from m$, such that $o \apart a,b,c,d$ and $a,c \in n_1$ and $b,d \in
n_2$ and $n_1 \preparallel n_2$ and $l \apart n_1$.

\ind Then $oa = ob$, so $\vec oa \propto \vec ob$.

\ind Also $l \preparallel l \meets_a n_1 \preparallel n_2$,

\ind so by theorem~3.4(x) $l \apart n_2$, so $l \meets_b n_2$.

\ind Suppose $l = m$.

\iind Then $c \in l,n_1$ and $d \in l,n_2$, so $c = a$ and $d = b$,

\iind so by theorem~3.35(ix) $\propB{\vec oa}{\vec ob}{\vec oc}{\vec od}$.

\ind This shows that $l = m \imp \propB{\vec oa}{\vec ob}{\vec oc}{\vec od}$.

\ind Suppose $l \apart m$.

\iind Thus $l \meets_o m$, so $c,d \out l = oa = ob$,

\iind so $o,a,c$ are contralinear and $a \apart c$ and $b \apart d$,

\iind so $ac = n_1$ and $bd = n_2$,

\iind so by part~(iii) $\propB{\vec oa}{\vec ob}{\vec oc}{\vec od}$.

\ind This shows that $l \apart m \imp \propB{\vec oa}{\vec ob}{\vec oc}{\vec
od}$.

\ind By theorem~3.35(xv) $\propB{\vec oa}{\vec ob}{\vec oc}{\vec od}$ is a
negative statement,

\ind so by theorem~0.1 $\propB{\vec oa}{\vec ob}{\vec oc}{\vec od}$.

This shows that $\forall n_1,n_2,l,m\ \forall o\from l,m\ \forall a,b \from l\
\forall c,d \from m\ (o \apart a,b,c,d \and a,c \in n_1 \and b,d \in n_2 \and
n_1 \preparallel n_2 \and l \apart n_1 \imp \propB{\vec oa}{\vec ob}{\vec
oc}{\vec od})$.

\medbreak

(v)

Consider any planes $P,Q$, any lines $l,m$, and any points $o\from l,m$ and $a,b
\from l$ and $c,d \from m$, such that $o \apart a,b,c,d$ and $a,c \in P$ and
$b,d \in Q$ and $P \preparallel Q$ and $l \liesout P$.

\ind Then $oa = ob$,

\ind so $\vec oa \propto \vec ob$.

\ind Also $P \meets_a l$,

\ind so by theorem~3.5(vi) $Q \meets l$, so in fact $Q \meets_b l$.

\ind Suppose $l = m$.

\iind Then $c \in P,l$ and $d \in Q,l$, so $c = a$ and $d = b$,

\iind so by theorem~3.35(ix) $\propB{\vec oa}{\vec ob}{\vec oc}{\vec od}$.

\ind This shows that $l = m \imp \propB{\vec oa}{\vec ob}{\vec oc}{\vec od}$.

\ind Suppose $l \apart m$.

\iind Then $l \meets_o m$, so $c \out l = oa$, i.e., $o,a,c$ are contralinear,

\iind so choose the plane $R \equiv oac$.

\iind Then $o,a,b \in l \liesin R$ and $c,d \in m \liesin R$.

\iind Since $P \meets_a l$ and $Q \meets_b l$ we have $o \out P,Q$, so $R \apart
P,Q$,

\iind while $a \in P,R$ and $b \in Q,R$,

\iind so $P,Q \meets R$,

\iind so choose the lines $n_1,n_2$ such that $P \meets_{n_1} R$ and
$Q \meets_{n_2} R$.

\iind Then $a,c \in n_1$ and $b,d \in n_2$,

\iind and by theorem~3.7 $n_1 \preparallel n_2$.

\iind Moreover since $c \out l$ and $c \in n_1$ we have $l \apart n_1$.

\iind Then by part~(iv) $\propB{\vec oa}{\vec ob}{\vec oc}{\vec od}$.

\ind This shows that $l \apart m \imp \propB{\vec oa}{\vec ob}{\vec oc}{\vec
od}$.

\ind Then by theorem~0.1 $\propB{\vec oa}{\vec ob}{\vec oc}{\vec od}$.

This shows that $\forall P,Q\ \forall l,m\ \forall o\from l,m\ \forall a,b \from
l\ \forall c,d \from m\ (o \apart a,b,c,d \and a,c \in P \and b,d\in Q \and P
\preparallel Q \and l \liesout P \imp \propB{\vec oa}{\vec ob}{\vec oc}{\vec
od})$.

\medbreak

(vi)

Consider any planes $P,Q,R,S$, any lines $l,l'$, and any points $a,b,c,d \in l$
and $a',b',c',d' \in l'$, such that $a,a' \in P$ and $b,b' \in Q$ and $c,c' \in
R$ and $d,d' \in S$ and $a \apart b$ and $c \apart d$ and $l \liesout P$ and $P
\preparallel Q,R,S$.

\ind Then $P \meets_a l$,

\ind so by theorem~3.5(vi) $Q,R,S \meets l$.

\ind Thus $Q \meets_b l$ and $R \meets_c l$ and $S \meets_d l$,

\ind so since $a \apart b$ this gives $b \out P$, so $P \apart Q$,

\ind so by theorem~3.5(iv) $P \parallel Q$,

\ind so $a' \apart b'$ and $a' \out Q$ and $b' \out P$,

\ind so $l' \liesout P,Q$, so $P \meets_{a'} l'$ and $Q \meets_{b'}
l'$.

\ind Similarly $R \parallel S$, so $c' \apart d'$ and $R \meets_{c'} l'$
and $S \meets_{d'} l'$.

\ind By theorem~2.11 choose points $o,e$ such that $\B(o,a,e)$ and $\B(o,b,e)$
and $\B(o,c,e)$ and $\B(o,d,e)$.

\ind Thus $o,e \in l$ and $a \sim_o b,c,d$.

\ind By theorem~3.8(ii) choose the plane $T$ such that $o \in T$ and $T
\preparallel P$.

\ind By theorem~3.5(vi) $T \meets l$, so $l \liesout T$.

\ind By theorem~3.8(i) choose the line $l^*$ such that $o \in l^*$ and
$l' \preparallel l^*$.

\ind Then by theorem~3.4(viii) $P,Q,R,S \meets l^*$,

\ind so choose the points $a^*,b^*,c^*,d^*$ such that $P \meets_{a^*} l^*$ and
$Q \meets_{b^*} l^*$ and $R \meets_{c^*} l^*$ and $S \meets_{d^*} l^*$.

\ind Then by theorem~3.9(iii) $a^* \sim_o b^*,c^*,d^*$,

\ind so by part~(v) $\propB{\vec oa}{\vec ob}{\vec o{a^*}}{\vec o{b^*}}$.

\ind By theorem~3.36(i) $\propB{\vec oa}{-\vec oa}{\vec o{a^*}}{-\vec o{a^*}}$,

\ind so since $a \apart b$ theorem~3.36(ii) gives
$\propB{\vec oa}{\vec ab}{\vec o{a^*}}{\vec{a^*}{b^*}}$.

\ind Similarly $\propB{\vec oc}{\vec cd}{\vec o{c^*}}{\vec{c^*}{d^*}}$.

\ind Part~(v) also gives $\propB{\vec oa}{\vec oc}{\vec o{a^*}}{\vec
o{c^*}}$.

\ind Combining the last three statements using theorem~3.35(vii,viii) gives
$\propB{\vec ab}{\vec cd}{\vec{a^*}{b^*}}{\vec{c^*}{d^*}}$.

\ind But by theorem~3.25(xviii) $\vec{a'}{b'} = \vec{a^*}{b^*}$ and
$\vec{c'}{d'} = \vec{c^*}{d^*}$,

\ind so $\propB{\vec ab}{\vec cd}{\vec{a'}{b'}}{\vec{c'}{d'}}$.

This shows that $\forall P,Q,R,S\ \forall l,l'\ \forall a,b,c,d \from l\ \forall
a',b',c',d' \from l'\ (a,a' \in P \and b,b' \in Q \and c,c' \in R \and d,d' \in
S \and a \apart b \and c \apart d \and l \liesout P \and P \preparallel Q,R,S
\imp \propB{\vec ab}{\vec cd}{\vec{a'}{b'}}{\vec{c'}{d'}})$.

\medbreak

(vii)

Consider any separate lines $l,m$, any point $o\from l,m$, and any points
$a,b\from l$ and $c,d\from m$, such that $o \apart a,b$ and $ac \preparallel
bd$.

\ind Note that $l \meets_o m$, so $a,b \out m$, so $a \apart c$ and $b \apart
d$.

\ind By theorem~1.11(ii) choose the plane $P$ such that $l,m \liesin P$.

\ind Then $o,a,b,c,d \in P$ and $ac,bd \liesin P$.

\ind Suppose $o = c$.

\iind Then $l = ac \preparallel bd$ and $b \in l,bd$,

\iind so by theorem~3.8(i) $l = bd$,

\iind so $d \in l$, so $d = o$,

\iind so $\vec oa = -\vec ac$ and $\vec ob = -\vec bd$,

\iind and also $\vec oa \propto \vec ob$,

\iind so by theorem~3.36(vi) $\propB{\vec oa}{\vec ob}{\vec ac}{\vec bd}$.

\ind This shows that $o = c \imp \propB{\vec oa}{\vec ob}{\vec ac}{\vec bd}$.

\ind Suppose $o \apart c$.

\iind Then since $l \meets_o m$ and $c \in m$ we have $c \out l = oa$,

\iind i.e., $o,a,c$ are contralinear,

\iind and $l \apart ac$.

\iind Now $a \sim_{ol} b \OR a \simapart_{ol} b$,

\iind i.e., $a \sim_o b \OR \B(a,o,b)$.

\iind Suppose $a \sim_o b$.

\iiind Then by theorem~3.10(v) $c \sim_o d$,

\iiind so by part~(i) $\propB{\vec oa}{\vec ob}{\vec oc}{\vec od}$.

\iind This shows that $a \sim_o b \imp
\propB{\vec oa}{\vec ob}{\vec oc}{\vec od}$.

\iind Suppose $\B(a,o,b)$.

\iiind Then by theorem~3.10(vi) $\B(c,o,d)$,

\iiind so by part~(ii) $\propB{\vec oa}{\vec ob}{\vec oc}{\vec od}$.

\iind This shows that $\B(a,o,b) \imp
\propB{\vec oa}{\vec ob}{\vec oc}{\vec od}$.

\iind Thus in both cases $\propB{\vec oa}{\vec ob}{\vec oc}{\vec od}$.

\iind Then, since $\vec oa + \vec ac \equiv \vec oc$ and $\vec ob + \vec bd
\equiv \vec od$ and $\vec ac \apart \0$, theorem~3.35(x,xiv) give $\propB{\vec
oa}{\vec ob}{\vec ac}{\vec bd}$.

\ind This shows that $o \apart c \imp \propB{\vec oa}{\vec ob}{\vec ac}{\vec
bd}$.

\ind Hence by theorem~0.1 $\propB{\vec oa}{\vec ob}{\vec ac}{\vec bd}$.

This shows that $\forall^\# l,m\ \forall o\from l,m\ \forall a,b\from l\ \forall
c,d\from m\ (o \apart a,b \and ac \preparallel bd \imp \propB{\vec oa}{\vec
ob}{\vec ac}{\vec bd})$. \qed }

\subhead{3.5. Vector ratios}
Now we begin to construct a number system from the vectors of the geometry; we
shall use this to set up a coordinate system. At first we have only positive
numbers, constructed as ratios of vectors in the same direction.

\defn A \i{vector ratio} is a pair $(\u,\v)$ of vectors such that $\u \isosense
\v$. I shall use variables $A$, $B$, $C$, \dots, possibly with subscripts or
primes, to range over vector ratios. $VR$ is the class of vector ratios.

Define equality for vector ratios by
$$ (\u,\v) = (\x,\y) \iff \propB\u\v\x\y $$
and apartness by
$$\eqalignno{
(\u,\v) \apart (\x,\y)
&\iff \exists\u'\ (\u \apart \u' \and \propB{\u'}\v\x\y) &\text{(a)}\cr
&\iff \exists\v'\ (\v \apart \v' \and \propB\u{\v'}\x\y) &\text{(b)}\cr
&\iff \exists\x'\ (\x \apart \x' \and \propB\u\v{\x'}\y) &\text{(c)}\cr
&\iff \exists\y'\ (\y \apart \y' \and \propB\u\v\x{\y'}). &\text{(d)}\cr
}$$

\theorem 3.38.

\item{(i)} The four conditions for apartness of vector ratios are equivalent.

\item{(ii)} $(VR,=,\apart)$ is a sharp set.

\item{(iii)} $\forall A\ \forall \v\!\apart\!\0\ \exists!\u\ (\u \isosense \v
\and A = (\u,\v))$

\item{(iv)} $\forall A,B\ \forall\u,\v,\w\ (\u,\v \isosense \w \and A = (\u,\w)
\and B = (\v,\w) \imp (A \apart B \iff \u \apart \v))$

\indentedlayout{

\proof

(i)

Consider any vector ratios $(\u,\v)$ and $(\x,\y)$.

\ind Then by theorem~3.32(viii,iv) $\u\propto\v$ and $\x\propto\y$ and
$\u,\v,\x,\y\apart\0$.

\ind Assume condition~(a).

\iind Choose a vector $\u'$ such that $\u \apart \u'$ and $\propB{\u'}\v\x\y$.

\iind By theorem~3.35(i) choose the vector $\v'$ such that $\propB\x\y\u{\v'}$.

\iind By theorem~3.35(xi) $\propB{\u'}\v\u{\v'}$,

\iind so by theorem~3.35(iv) $\v \apart \v'$.

\iind By theorem~3.35(x) $\propB\u{\v'}\x\y$.

\iind Thus $\exists\v'\ (\v \apart \v' \and \propB\u{\v'}\x\y)$.

\ind This shows that condition~(a) implies condition~(b).

\ind Similarly condition~(b) implies condition~(a)

\ind and condition~(c) $\iff$ condition~(d).

\ind Assume condition~(a).

\iind Choose a vector $\u'$ such that $\u \apart \u'$ and $\propB{\u'}\v\x\y$.

\iind By theorem~3.35(i) choose the vector $\x'$ such that $\propB\v\u\y{\x'}$.

\iind By theorem~3.35(viii) $\propB{\u'}\u\x{\x'}$,

\iind so by theorem~3.35(iii) $\x \apart \x'$.

\iind By theorem~3.35(vii) $\propB\u\v{\x'}\y$.

\iind Thus $\exists\x'\ (\x \apart \x' \and \propB\u\v{\x'}\y)$.

\ind This shows that condition~(a) implies condition~(c).

\ind Similarly condition~(c) implies condition~(a).

This shows that the four conditions for apartness are equivalent.

\medbreak

(ii)

There are four conditions to check for a sharp set.

\under{$\forall A\ A = A$.} This is immediate from theorem~3.35(ix).

\under{$\forall A,B\ (A \apart B \imp B \apart A)$.} This is immediate
from theorem~3.35(x).

\smallbreak

\under{$\forall A,B,C\ (A \apart C \imp A \apart B \OR B \apart C)$}

Consider any vector ratios $A\equiv(\u,\v)$, $B\equiv(\w,\x)$, $C\equiv(\y,\z)$
such that $A \apart C$.

\ind Choose a vector $\z'$ such that $\z \apart \z'$ and $\propB\u\v\y{\z'}$.

\ind Now $\u \propto \v$ and $\y \propto \z$ and $\w\apart\0$.

\ind By theorem~3.35(i) choose the vector $\x'$ such that $\propB\u\v\w{\x'}$.

\ind Then by theorem~3.35(x,xi) $\propB\w{\x'}\y{\z'}$.

\ind By theorem~3.35(i) choose the vector $\x''$ such that $\propB\y\z\w{\x''}$.

\ind Then by theorem~3.35(vii,x) $\propB{\x''}\w\z\y$,

\ind so by theorem~3.35(viii) $\propB{\x''}{\x'}\z{\z'}$,

\ind so by theorem~3.35(iii) $\x'' \apart \x'$,

\ind so $\x'' \apart \x \OR \x \apart \x'$.

\ind If $\x'' \apart \x$ then $(\y,\z) \apart (\w,\x)$, so $(\w,\x) \apart
(\y,\z)$.

\ind If $\x \apart \x'$ then $(\u,\v) \apart (\w,\x)$.

\ind Thus $(\u,\v) \apart (\w,\x) \OR (\w,\x) \apart (\y,\z)$.

This shows that $\forall A,B,C\ (A \apart C \imp A \apart B \OR B \apart C)$.

\smallbreak

\under{$\forall A,B\ (A = B \iff \NOT\, A \apart B)$}

Consider any vector ratios $A\equiv(\u,\v)$ and $B\equiv(\x,\y)$.

\ind Then $\u\propto\v$ and $\x\apart\0$.

\ind Suppose $(\u,\v)=(\x,\y)$ and $(\u,\v) \apart (\x,\y)$.

\iind Then $\propB\u\v\x\y$.

\iind Also, choose a vector $\y'$ such that $\y\apart\y'$ and
$\propB\u\v\x{\y'}$.

\iind By theorem~3.35(i) $\y=\y'$.

\iind This is a contradiction.

\ind This shows that $(\u,\v)=(\x,\y) \imp \NOT\, (\u,\v) \apart (\x,\y)$.

\ind Suppose $\NOT\, (\u,\v) \apart (\x,\y)$.

\iind By theorem~3.35(i) choose the vector $\y'$ such that $\propB\u\v\x{\y'}$.

\iind Then $\NOT\, \y\apart\y'$,

\iind i.e., $\y=\y'$,

\iind so $\propB\u\v\x\y$,

\iind so $(\u,\v)=(\x,\y)$.

\ind This shows that $\NOT\, (\u,\v) \apart (\x,\y) \imp (\u,\v)=(\x,\y)$.

This shows that $\forall A,B\ (A = B \iff \NOT\, A \apart B)$.

\smallbreak

Thus vector ratios form a sharp set.

\medbreak

(iii)

Consider any vector ratio $A \equiv (\x,\y)$ and any positive vector $\v$.

\ind Then $\x \isosense \y$, so by theorem~3.32(viii) $\x \propto \y$,

\ind so by theorem~3.35(i) there is a unique vector $\u$ such that
$\propB\y\x\v\u$,

\ind and by theorem~3.35(vii) this is the unique vector $\u$ such that
$\propB\x\y\u\v$, i.e., $A = (\u,\v)$.

\ind Note also that by theorem~3.35(v) this $\u$ satisfies $\u \isosense \v$.

\ind Thus $\exists!\u\ (\u \isosense \v \and A = (\u,\v))$.

This shows that $\forall A\ \forall \v\!\apart\!\0\ \exists!\u\ (\u \isosense \v
\and A = (\u,\v))$.

\medbreak

(iv)

Consider any vector ratios $A,B$ and any vectors $\u,\v,\w$ such that $\u,\v
\isosense \w$ and $A = (\u,\w)$ and $B = (\v,\w)$.

\ind Suppose $A \apart B$.

\iind Then by part~(ii) $A \apart (\u,\w) \OR (\u,\w) \apart (\v,\w) \OR
(\v,\w) \apart B$.

\iind But the cases $A \apart (\u,\w)$ and $(\v,\w) \apart B$ are excluded by
hypothesis,

\iind so in fact $(\u,\w) \apart (\v,\w)$,

\iind so choose a vector $\u'$ such that $\u \apart \u'$ and
$\propB{\u'}\w\v\w$.

\iind Then by theorem~3.35(vii,x) $\propB\w\v\w{\u'}$.

\iind By theorem~3.35(ii) $\w \propto \v$ and $\w \apart \0$,

\iind so by theorem~3.35(ix) $\propB\w\v\w\v$.

\iind Thus by theorem~3.35(i) $\u' = \v$,

\iind so $\u \apart \u' = \v$.

\ind This shows that $A \apart B \imp \u \apart \v$.

\ind Conversely suppose $\u \apart \v$.

\iind By theorem~3.32(viii) $\v \propto \w$,

\iind so by theorem~3.35(ix) $\propB\v\w\v\w$,

\iind so $\exists\v'\ (\u \apart \v' \and \propB{\v'}\w\v\w)$,

\iind i.e., $(\u,\w) \apart (\v,\w)$,

\iind so by part~(ii) $(\u,\w) \apart A \OR A \apart B \OR B \apart (\v,\w)$.

\iind But the cases $(\u,\w) \apart A$ and $B \apart (\v,\w)$ are excluded by
hypothesis,

\iind so in fact $A \apart B$.

\ind This shows that $\u \apart \v \imp A \apart B$.

This shows that $\forall A,B\ \forall\u,\v,\w\ (\u,\v \isosense \w \and A =
(\u,\w) \and B = (\v,\w) \imp (A \apart B \iff \u \apart \v))$. \qed }

\defn Define addition of vector ratios by
$$ (\u,\v) + (\x,\y) \equiv (\u + \x',\v) $$
where $\x'$ is the vector such that $\propB\x\y{\x'}\v$.

\theorem 3.39.

\item{(i)} Addition is a well-defined function mapping vector ratios to vector
ratios, up to equality.

\item{(ii)} $\forall\u,\v,\w\ (\u,\v \isosense \w \imp (\u,\w)+(\v,\w) =
(\u+\v,\w))$

\item{(iii)} $\forall A,B,C\ (A+B \apart A+C \iff B \apart C)$

\item{(iv)} $\forall A,B\ A + B = B + A$

\item{(v)} $\forall A,B,C\ (A+B)+C = A+(B+C)$

\indentedlayout{

\proof

(i)

Consider any vector ratios $(\u,\v)$ and $(\x,\y)$.

\ind Since $\u \isosense \v$ and $\x \isosense \y$ theorem~3.32(viii,iv) give
$\u \propto \v$ and $\x \propto \y$ and $\v \apart \0$,

\ind so by theorem~3.35(i) choose a vector $\x'$ such that $\propB\y\x\v{\x'}$.

\ind By theorem~3.35(vii) $\propB\x\y{\x'}\v$.

\ind Thus a value for $(\u,\v)+(\x,\y)$ is $(\u+\x',\v)$.

\ind Note that by theorem~3.35(v) $\x' \isosense \v$,

\ind so by theorem~3.31(v) $\u+\x' \isosense \v$, i.e., $(\u+\x',\v)$ is
a vector ratio.

\ind To show uniqueness up to equality, consider any vectors
$\x',\x''$ such that $\propB\x\y{\x'}\v$ and $\propB\x\y{\x''}\v$.

\iind Then by theorem~3.35(x,xi) $\propB{\x'}\v{\x''}\v$,

\iind so by theorem~3.35(iv) $\x'=\x''$,

\iind so $\u+\x'=\u+\x''$,

\iind so by theorem~3.38(iv) $(\u+\x',\v)=(\u+\x'',\v)$.

\ind This shows that the value for $(\u,\v)+(\x,\y)$ is unique up to equality.

This shows that addition is a well-defined function mapping vector ratios to
vector ratios, up to equality.

\medbreak

(ii)

Consider any vectors $\u,\v,\w$ such that $\u,\v \isosense \w$.

\ind Then by theorem~3.31(v) $\u+\v \isosense \w$.

\ind Now $(\u,\w)$ and $(\v,\w)$ and $(\u+\v,\w)$ are vector ratios and by
theorem~3.32(viii) $\v \propto \w$,

\ind so by theorem~3.35(ix) $\propB\v\w\v\w$,

\ind so $(\u,\w) + (\v,\w) \equiv (\u+\v,\w)$.

This shows that $\forall\u,\v,\w\ (\u,\v \isosense \w \imp (\u,\w)+(\v,\w) =
(\u+\v,\w))$.

\medbreak

(iii)

Consider any vector ratios $A \equiv (\u,\v)$, $B \equiv (\w,\x)$ and $C \equiv
(\y,\z)$.

\ind Then $\w \isosense \x$ and $\y \isosense \z$,

\ind Choose the vectors $\w',\y'$ in the construction of $A+B$ and $A+C$ such
that $\propB\w\x{\w'}\v$ and $\propB\y\z{\y'}\v$ and $A+B \equiv (\u+\w',\v)$
and $A+C \equiv (\u+\y',\v)$.

\ind By theorem~3.35(v) $\w' \isosense \v$ and $\y' \isosense \v$, so $(\w',\v)$
and $(\y',\v)$ are vector ratios,

\ind and $B = (\w',\v)$ and $C = (\y',\v)$.

\ind Then by theorem~3.38(iv)
$A+B \apart A+C \iff \u+\w' \apart \u+\y' \iff \w' \apart \y' \iff B \apart C$.

This shows that $\forall A,B,C\ (A+B \apart A+C \iff B \apart C)$.

\medbreak

(iv)

Consider any vector ratios $A \equiv (\u,\v)$ and $B \equiv (\x,\y)$.

\ind Choose the vectors $\x',\u'$ in the construction of $A+B$ and $B+A$ such
that $\propB\x\y{\x'}\v$ and $\propB\u\v{\u'}\y$ and $A+B \equiv (\u+\x',\v)$
and $B+A \equiv (\x+\u',\y)$.

\ind Then $\u+\x' \isosense \v$,

\ind so by theorem~3.31(ii) $\u+\x' \apart \0$.

\ind By theorem~3.35(x) $\propB{\x'}\v\x\y$,

\ind so by theorem~3.36(iii) $\propB{(\u+\x')}\v{(\u'+\x)}\y$,

\ind i.e., $\propB{(\u+\x')}\v{(\x+\u')}\y$,

\ind so $A+B = B+A$.

This shows that $\forall A,B\ A + B = B + A$.

\medbreak

(v)

Consider any vector ratios $A \equiv (\u,\x)$, $B,C$.

\ind Then $\u \isosense \x$ and by theorem~3.31(ii) $\x \apart \0$,

\ind so by theorem~3.38(iii) choose the vectors $\v,\w$ such that $\v,\w
\isosense \x$ and $B = (\v,\x)$ and $C = (\w,\x)$.

\ind Then by parts~(ii,iii,iv) $(A+B)+C
= ((\u,\x)+(\v,\x))+(\w,\x) = ((\u+\v)+\w,\x) = (\u+(\v+\w),\x) =
(\u,\x)+((\v,\x)+(\w,\x)) = A+(B+C)$.

This shows that $\forall A,B,C\ (A+B)+C = A+(B+C)$. \qed }

\local{
\medskip\f
From now on I shall use the obvious properties of vector ratio addition, namely
theorem~3.39(iv,v) and the contrapositive of (iii), tacitly. }

\defn Define multiplication of vector ratios by
$$ (\u,\v) \times (\x,\y) \equiv (\u',\y) $$
where $\u'$ is the vector such that $\propB\u\v{\u'}\x$. I shall often write $A
\times B$ as $AB$.

\theorem 3.40.

\item{(i)} Multiplication is a well-defined function mapping vector ratios to
vector ratios.

\item{(ii)} $\forall\u,\v,\w\ (\u \isosense \v \isosense \w \imp (\u,\v) \times
(\v,\w) = (\u,\w))$

\item{(iii)} $\forall A,B,C\ (AC \apart BC \iff A \apart B \iff CA \apart CB)$

\item{(iv)} $\forall A,B,C\ (AB)C = A(BC)$

\item{(v)} $\forall A,B,C\ (A+B)C = AC+BC$

\item{(vi)} $\forall A,B,C\ A(B+C) = AB + AC$.

\medskip\f
(Note that we cannot show that multiplication is commutative.)

\indentedlayout{

\proof

(i)

Consider any vector ratios $(\u,\v)$ and $(\x,\y)$.

\ind Since $\u \isosense \v$ and $\x \isosense \y$ theorem~3.32(viii) and
theorem~3.31(ii) give $\u \propto \v$ and $\x \apart \0$,

\ind so by theorem~3.35(i) choose a vector $\u'$ such that $\propB\v\u\x{\u'}$.

\ind By theorem~3.35(vii) $\propB\u\v{\u'}\x$.

\ind Thus a value for $(\u,\v) \times (\x,\y)$ is $(\u',\y)$.

\ind Note that by theorem~3.35(v) $\u' \isosense \x \isosense \y$,

\ind so $(\u',\y)$ is a vector ratio.

\ind To show uniqueness up to equality, consider any vectors $\u',\u''$ such
that $\propB\u\v{\u'}\x$ and $\propB\u\v{\u''}\x$.

\iind Then by theorem~3.35(x,xi) $\propB{\u'}\x{\u''}\x$,

\iind so by theorem~3.35(iv) $\u'=\u''$,

\iind so by theorem~3.38(iv) $(\u',\y) = (\u'',\y)$.

\ind This shows that the value for $(\u,\v) \times (\x,\y)$ is unique up to
equality.

This shows that multiplication is a well-defined function mapping vector ratios
to vector ratios.

\medbreak

(ii)

Consider any vectors $\u,\v,\w$ such that $\u \isosense \v,\w$.

\ind By theorem~3.32(viii) $\u \propto \v$,

\ind so by theorem~3.35(ix) $\propB\u\v\u\v$,

\ind so $(\u,\v) \times (\v,\w) = (\u,\w)$.

This shows that $\forall\u,\v,\w\ (\u \isosense \v \isosense \w \imp (\u,\v)
\times (\v,\w) = (\u,\w))$.

\medbreak

(iii)

Consider any vector ratios $A \equiv (\u,\v)$, $B \equiv (\w,\x)$ and
$C\equiv(\y,\z)$.

\ind Choose the vectors $\u',\w'$ in the construction of $AC$ and $BC$ such
that $\propB\u\v{\u'}\y$ and $\propB\w\x{\w'}\y$ and $AC \equiv (\u',\z)$ and
$BC \equiv (\w',\z)$.

\ind Then by theorem~3.35(v) $\u',\w' \isosense \y$, so
$(\u',\y)$ and $(\w',\y)$ are vector ratios,

\ind and $A = (\u',\y)$ and $B = (\w',\y)$.

\ind Then by theorem~3.38(iv) $AC \apart BC \iff \u' \apart \w' \iff A \apart
B$.

\ind Now choose the vectors $\y',\y''$ in the construction of $CA$ and $CB$ such
that $\propB\y\z{\y'}\u$ and $\propB\y\z{\y''}\w$ and $CA \equiv (\y',\v)$ and
$CB \equiv (\y'',\x)$.

\ind Now $\v \apart \0$,

\ind so by theorem~3.38(iii) choose the vector $\y'''$ such that $\y'''
\isosense \v$ and $CB = (\y''',\v)$,

\ind and choose the vector $\w''$ such that $\w'' \isosense \v$ and $B =
(\w'',\v)$,

\ind These two give $\propB{\y''}\x{\y'''}\v$ and $\propB\w\x{\w''}\v$.

\ind Then by theorem~3.35(vii,viii) $\propB{\y''}\w{\y'''}{\w''}$,

\ind so since $\propB\y\z{\y'}\u$ and $\propB\y\z{\y''}\w$ theorem~3.35(x,xi)
give $\propB{\y'}\u{\y'''}{\w''}$,

\ind so
$$\eqqalign\quad{
A \apart B &\iff \u \apart \w'' &\text{by theorem~3.38(iv).} \cr
&\iff \y' \apart \y''' &\text{by theorem~3.35(iv)} \cr
&\iff CA \apart CB &\text{by theorem~3.38(iv).} \cr
}$$

This shows that $\forall A,B,C\ (AC \apart BC \iff A \apart B \iff CA \apart
CB)$.

\medbreak

(iv)

Consider any vector ratios $A$ and $B \equiv (\w,\x)$ and $C \equiv (\y,\z)$.

\ind Then $\w \isosense \x$ and $\y \isosense \z$ and $\w,\y \apart \0$,

\ind so by theorem~3.38(iii) choose the vector $\u$ such that $\u
\isosense \w$ and $A = (\u,\w)$,

\ind and choose the vector $\u'$ such that $\u' \isosense \y$ and $AB =
(\u',\y)$,

\ind and choose the vector $\w'$ such that $\w' \isosense \y$ and $B =
(\w',\y)$.

\ind Note that $\u' \isosense \y \isosense \w'$ and $\w' \isosense \y \isosense
\z$.

\ind By parts~(ii,iii) $AB = (\u,\w) \times (\w,\x) = (\u,\x)$ and $(AB)C =
(\u',\y) \times (\y,\z) = (\u',\z)$ and $BC = (\w',\y) \times (\y,\z) =
(\w',\z)$.

\ind Then $\propB\w\x{\w'}\y$ and $\propB\u\x{\u'}\y$,

\ind so by theorem~3.35(vii,viii) $\propB\u\w{\u'}{\w'}$,

\ind so $A = (\u',\w')$,

\ind so by parts~(ii,iii) $A(BC) = (\u',\w') \times (\w',\z) = (\u',\z)$.

\ind Thus $(AB)C = A(BC)$.

This shows that $\forall A,B,C\ (AB)C = A(BC)$.

\medbreak

(v)

Consider any vector ratios $A$ and $B$ and $C \equiv (\y,\z)$.

\ind Then $\y \isosense \z$ and $\y \apart \0$,

\ind so by theorem~3.38(iii) choose the vectors $\u,\w$ such that $\u,\w
\isosense \y$ and $A = (\u,\y)$ and $B = (\w,\y)$.

\ind Then by parts~(ii,iii) $AC = (\u,\y) \times (\y,\z) = (\u,\z)$ and $BC
= (\w,\y) \times (\y,\z) = (\w,\z)$,

\ind and by theorem~3.39(ii) $AC + BC = (\u,\z) + (\w,\z) = (\u+\w,\z)$,

\ind but also $A+B = (\u,\y) + (\w,\y) = (\u+\w,\y)$,

\ind so by parts~(ii,iii) $(A+B)C = (\u+\w,\y) \times (\y,\z) =
(\u+\w,\z)$.

\ind So $(A+B)C = AC+BC$.

This shows that $\forall A,B,C\ (A+B)C = AC+BC$.

\medbreak

(vi)

Consider any vector ratios $A$ and $B \equiv (\w,\x)$ and $C$.

\ind Then $\w \isosense \x$ and $\w,\x \apart \0$,

\ind so by theorem~3.38(iii) choose the vector $\y$ such that $\y \isosense
\x$ and $C = (\y,\x)$.

\ind Then by theorem~3.39(ii) $B+C = (\w,\x) + (\y,\x) = (\w+\y,\x)$.

\ind Also $\y \apart \0$,

\ind so by theorem~3.38(iii) choose the vectors $\u,\u'$ such that $\u
\isosense \w$ and $\u' \isosense \y$ and $A = (\u,\w) = (\u',\y)$.

\ind Then by parts~(ii,iii) $AB = (\u,\w) \times (\w,\x) = (\u,\x)$ and
$AC = (\u',\y) \times (\y,\x) = (\u',\x)$,

\ind and by theorem~3.39(ii) $AB + AC = (\u,\x) + (\u',\x)
= (\u+\u',\x)$.

\ind Also $\propB\u\w{\u'}\y$;

\ind and $\u \isosense \w \isosense \x \isosense \y \isosense \u'$, so by
theorem~3.31(iii,v) $\u+\u' \isosense \u'$, so by theorem~3.31(ii) $\u+\u'
\apart \0$;

\ind hence by theorem~3.35(xiv) $\propB{(\u+\u')}{(\w+\y)}{\u'}\y$,

\ind so by theorem~3.35(v) $\u+\u' \isosense \w+\y$ and
$(\u+\u',\w+\y) = (\u',\y) = A$,

\ind so by parts~(ii,iii) $A(B+C) = (\u+\u',\w+\y) \times (\w+\y,\x)
= (\u+\u',\x)$.

\ind Thus $A(B+C) = AB + AC$.

This shows that $\forall A,B,C\ A(B+C) = AB + AC$. \qed }

\local{\medbreak\f
From now on I shall use the obvious properties of vector ratio multiplication,
namely theorem~3.40(iv,v,vi) and the contrapositive of (iii), tacitly.}

\defn Define the vector ratio $\1 \equiv (\u,\u)$, for an arbitrary positive
vector $\u$.

\defn Define the inverse function on vector ratios by
$$ (\u,\v)\inv \equiv (\v,\u). $$

\theorem 3.41.

\item{(i)} The value of $\1$ is independent of the choice of $\u$, up to
equality.

\item{(ii)} $\forall A\ \1 A = A = A\1$

\item{(iii)} $\forall A,B\ (A\inv \apart B\inv \iff A \apart B)$

\item{(iv)} $\forall A\ (A\inv)\inv = A$

\item{(v)} $\forall A\ AA\inv = \1 = A\inv A$

\item{(vi)} $\forall A,B,C\ (AB = C \iff A = CB\inv)$

\item{(vii)} $\forall A,B\ (AB)\inv = B\inv A\inv$

\indentedlayout{

\proof

(i)

Consider any positive vectors $\u,\u'$.

\ind By theorem~3.31(iii) $\u \isosense \u$ and $\u' \isosense \u'$, so
$(\u,\u)$ and $(\u',\u')$ are vector ratios.

\ind By theorem~3.35(vi) $\propB\u\u{\u'}{\u'}$,

\ind so $(\u,\u)=(\u',\u')$.

This shows that $\1$ is independent of the choice of $\u$, up to equality.

\medbreak

(ii)

Consider any vector ratio $A \equiv (\u,\v)$.

\ind By part~(i) $\1 A = (\u,\u) \times (\u,\v) = (\u,\v) = (\u,\v)
\times (\v,\v) = A\1$.

This shows that $\forall A\ \1 A = A = A\1$.

\medbreak

(iii)

Consider any vector ratios $A \equiv (\u,\v)$ and $B \equiv (\x,\y)$.

\ind By theorem~3.35(vii) $A \apart B \iff \exists\u'\ (\u \apart \u' \and
\propB{\u'}\v\x\y) \iff \newline
\exists\u'\ (\u \apart \u' \and \propB\v{\u'}\y\x) \iff
A\inv \apart B\inv$.

This shows that $\forall A,B\ (A\inv \apart B\inv \iff A \apart B)$.

\medbreak

(iv) is immediate from the definition.

\medbreak

(v) follows immediately from theorem~3.40(ii).

\medbreak

(vi)

Consider any vector ratios $A,B,C$.

\ind If $AB = C$ then by parts~(ii,v) $A = A\1 = ABB\inv = CB\inv$.

\ind If $A = CB\inv$ then by parts~(ii,v) $AB = CB\inv B = C\1 = C$.

This shows that $\forall A,B,C\ (AB = C \iff A = CB\inv)$.

\medbreak

(vii)

Consider any vector ratios $A,B$.

\ind Then by parts~(ii,v) $B\inv A\inv A B = \1$,

\ind so by parts~(ii,vi) $B\inv A\inv = \1(AB)\inv = (AB)\inv$.

This shows that $\forall A,B\ (AB)\inv = B\inv A\inv$. \qed }

\medbreak\f
From now on I shall use the algebraic properties of vector ratio inverses in
theorem~3.41 tacitly.

\defn Define order relations $<$ and $\le$ on vector ratios by
$$\eqalign{
A < B &\iff \exists C\ A+C = B \cr
A \le B &\iff \NOT\, B < A.
}$$

\theorem 3.42.

\item{(i)} $(VR,=,\apart,<,\le,<)$, is a linearly ordered set.

\item{(ii)} $\forall A,B\ A < A+B$

\item{(iii)} $\forall A,B,C\ (A+C < B+C \iff A < B)$

\item{(iv)} $\forall A,A',B,B'\ (A+B < A'+B' \imp A < A' \OR B < B')$

\item{(v)} $\forall A,B,C\ (AC < BC \iff A < B \iff CA < CB)$

\item{(vi)} $\forall A,A',B,B'\ (AB < A'B' \imp A < A' \OR B < B')$

\item{(vii)} $\forall A,B\ (A < B \iff B\inv < A\inv)$

\item{(viii)} $\forall\u,\v,\w\ (\u,\v \isosense \w \imp ((\u,\w) < (\v,\w)
\iff \v-\u \isosense \w))$

\indentedlayout{

\proof

(i) We must verify the following conditions.

\smallskip

\under{$\forall A,B\ \NOT(A < B \and B < A)$}

Consider any vector ratios $A \equiv (\u,\v)$ and $B$ such that $A < B$ and $B <
A$.

\ind By theorem~3.31(ii) $\v \apart \0$.

\ind Choose vector ratios $C$ and $D$ such that $A+C = B$ and $B+D = A$.

\ind By theorem~3.38(iii) choose the vector $\w$ such that $\w \isosense
\v$ and $C+D = (\w,\v)$.

\ind Now $\u \isosense \v$, so by theorem~3.31(v) $\u+\w \isosense \v$,

\ind so by theorem~3.39(ii) $(\u+\w,\v) = (\u,\v)+(\w,\v) = A+C+D = B+D =
A \equiv (\u,\v)$,

\ind so by theorem~3.38(iv) $\u+\w = \u$,

\ind so $\w = \0$.

\ind But this contradicts theorem~3.31(ii).

This shows that $\forall A,B\ \NOT(A < B \and B < A)$.

\smallbreak

\under{$\forall A,B,C\ (A < C \imp A < B \OR B < C)$}

Consider any vector ratios $A\equiv(\u,\y)$, $B,C$ such that $A < C$.

\ind Choose a vector ratio $D$ such that $A+D = C$.

\ind By theorem~3.31(ii) $\y \apart \0$,

\ind so by theorem~3.38(iii) choose the vectors $\v,\w,\x \isosense \y$ such
that $B = (\v,\y)$ and $C = (\w,\y)$ and $D = (\x,\y)$.

\ind Since $\u \isosense \y$ choose points $o,a,e$ such that $\u = \vec oa$ and
$\y = \vec oe$ and $a \sim_o e$.

\ind Choose the points $b,c$ such that $\v = \vec ob$ and $\w = \vec oc$.

\ind Then $b,c \sim_o e$.

\ind so $o \apart a,b,c,e$ and $a,b,c \in oe$.

\ind By theorem~3.39(ii) $(\u+\x,\y) = (\u,\y)+(\x,\y) = A+D = C = (\w,\y)$,

\ind so by theorem~3.38(iv) $\u+\x = \w$.

\ind By theorem~3.31(ii) $\x \apart \0$, so $\u \apart \w$,

\ind so by theorem~3.26(iii) $a \apart c$,

\ind so by theorem~2.23(ix) $b \sim_a c \OR b \sim_c a$.

\ind Suppose $b \sim_a c$.

\iind Then $\vec ab \isosense \vec ac = \vec oc - \vec oa = \w - \u = \x
\isosense \y$,

\iind so $(\vec ab,\y)$ is a vector ratio,

\iind and by theorem~3.39(ii)
$A + (\vec ab,\y) \equiv (\vec oa,\y) + (\vec ab,\y) = (\vec ob,\y) = B$,

\iind so $A < B$.

\ind This shows that $b \sim_a c \imp A < B$.

\ind Suppose $b \sim_c a$.

\iind Then $\vec cb \isosense \vec ca$,

\iind so by theorem~3.31(vii) $\vec bc \isosense \vec ac = \vec oc - \vec oa
= \w - \u = \x \isosense \y$,

\iind so $(\vec bc,\y)$ is a vector ratio,

\iind and by theorem~3.39(ii) $B + (\vec bc,\y) = (\vec ob,\y) + (\vec bc,\y)
\equiv (\vec oc,\y) = C$,

\iind so $B < C$.

\ind This shows that $b \sim_c a \imp B < C$.

\ind Thus $A < B \OR B < C$.

This shows that $\forall A,B,C\ (A < C \imp A < B \OR B < C)$.

\smallbreak

\under{$\forall A,B\ (A \apart B \iff A < B \OR B < A)$}

Consider any vector ratios $A \equiv (\u,\w)$ and $B$.

\ind By theorem~3.31(ii) $\w \apart \0$,

\ind so choose the vector $\v$ such that $\v \isosense \w$ and $B = (\v,\w)$.

\ind Since $\u \isosense \w \isosense \v$ choose points $o,a,b$ such that $\u =
\vec oa$ and $\v = \vec ob$ and $a \sim_o b$.

\ind Then $o,a,b \in oa$.

\ind Suppose $A \apart B$.

\iind By theorem~3.38(iv) $\u \apart \v$,

\iind so by theorem~3.26(iii) $a \apart b$,

\iind so by theorem~2.23(ix) $o \sim_b a \OR o \sim_a b$.

\iind Suppose $o \sim_b a$.

\iiind Then $\vec bo \isosense \vec ba$,

\iiind so by theorem~3.31(vii) $\vec ab \isosense \vec ob = \v \isosense \w$,

\iiind so $(\vec ab,\w)$ is a vector ratio,

\iiind and by theorem~3.39(ii) $A + (\vec ab,\w) = (\vec oa,\w)+(\vec ab,\w) =
(\vec ob,\w) = B$,

\iiind so $A < B$.

\iind This shows that $o \sim_b a \imp A < B$.

\iind Similarly $o \sim_a b \imp B < A$.

\iind Thus $A < B \OR B < A$.

\ind This shows that $A \apart B \imp A < B \OR B < A$.

\ind Conversely suppose $A < B$.

\iind Choose a vector ratio $C$ such that $A + C = B$.

\iind Choose the vector $\x$ such that $\x \isosense \w$ and $C = (\x,\w)$.

\iind Then by theorem~3.39(ii) $(\u+\x,\w) \equiv (\u,\w)+(\x,\w) = A+C = B =
(\v,\w)$,

\iind so by theorem~3.38(iv) $\u+\x = \v$,

\iind and by theorem~3.31(ii) $\x \apart \0$,

\iind so $\u \apart \v$,

\iind so by theorem~3.38(iv) $A \apart B$.

\ind This shows that $A < B \imp A \apart B$.

\ind Similarly $B < A \imp A \apart B$.

This shows that $\forall A,B\ (A \apart B \iff A < B \OR B < A)$.

\smallbreak

Since we have $\forall A,B\ (A \le B \iff \NOT\, B < A)$ by definition,

and $\forall A,B\ (A = B \iff \NOT\, A \apart B)$ from theorem~3.38(ii),

this is sufficient to show that vector ratios, with $=,\apart,<,\le$, form a
linearly ordered set.

\medbreak

(ii) is immediate.

\medbreak

(iii)

Consider any vector ratios $A,B,C$.

\ind Then $A+C < B+C \iff \exists D\ A+C+D = B+C \iff \exists D\ A+D = B \iff A
< B$.

This shows that $\forall A,B,C\ (A+C < B+C \iff A < B)$.

\medbreak

(iv)

Consider any vector ratios $A,A',B,B'$ such that $A+B < A'+B'$.

\ind Then by part~(i) $A+B < A'+B \OR A'+B < A'+B'$,

\ind so by part~(iii) $A < A' \OR B < B'$.

This shows that $\forall A,A',B,B'\ (A+B < A'+B' \imp A < A' \OR B < B')$.

\medbreak

(v)

Consider any vector ratios $A,B,C$.

\ind Suppose $A < B$.

\iind Choose a vector ratio $D$ such that $A + D = B$.

\iind Then $AC + DC = BC$,

\iind so $AC < BC$.

\ind This shows that $A < B \imp AC < BC$.

\ind Suppose $AC < BC$.

\iind Choose a vector ratio $D$ such that $AC + D = BC$.

\iind By theorem~3.41(ii,v) $A + DC\inv
= ACC\inv + DC\inv = (AC + D)C\inv = BCC\inv = B$,

\iind so $A < B$.

\ind This shows that $AC < BC \imp A < B$.

\ind The proof that $A < B \iff CA < CB$ is similar.

This shows that $\forall A,B,C\ (AC < BC \iff A < B \iff CA < CB)$.

\medbreak

(vi)

Consider any vector ratios $A,A',B,B'$ such that $AB < A'B'$.

\ind Then by part~(i) $AB < A'B \OR A'B < A'B'$,

\ind so by part~(v) $A < A' \OR B < B'$.

This shows that $\forall A,A',B,B'\ (AB < A'B' \imp A < A' \OR B < B')$.

\medbreak

(vii)

Consider any vector ratios $A,B$.

\ind Suppose $A < B$.

\iind By part~(v), $B\inv = B\inv\1 = B\inv AA\inv < B\inv BA\inv = \1 A\inv =
A\inv$.

\ind This shows that $A < B \imp B\inv < A\inv$.

\ind The converse follows by theorem~3.41(iv).

This shows that $\forall A,B\ (A < B \iff B\inv < A\inv)$.

\medbreak

(viii)

Consider any vectors $\u,\v,\w$ such that $\u,\v \isosense \w$.

\ind Suppose $(\u,\w) < (\v,\w)$.

\iind Choose a vector ratio $D$ such that $(\u,\w)+D = (\v,\w)$.

\iind Now $\w \apart \0$, so choose the vector $\x$ such that $D = (\x,\w)$.

\iind Then $\x \isosense \w$, so $\u+\x \isosense \w$,

\iind so by theorem~3.39(ii) $(\u+\x,\w) = (\u,\w) + (\x,\w) =
(\u,\w)+D = (\v,\w)$,

\iind so by theorem~3.38(iv) $\u+\x = \v$,

\iind so $\v-\u = \x \isosense \w$.

\ind This shows that $(\u,\w) < (\v,\w) \imp \v-\u \isosense \w$.

\ind Conversely suppose $\v-\u \isosense \w$.

\iind By theorem~3.39(ii) $(\u,\w) + (\v-\u,\w) = (\v,\w)$,

\iind so $(\u,\w) < (\v,\w)$.

\ind This shows that $\v-\u \isosense \w \imp (\u,\w) < (\v,\w)$.

This shows that $\forall\u,\v,\w\ (\u,\v \isosense \w \imp ((\u,\w) < (\v,\w)
\iff \v-\u \isosense \w))$. \qed }

\defn Define a function $\prat\cdot:\Q^+ \to VR$ by
$$ \forall m,n:\Z^+\ \medprat{\tfrac mn} = (m \u, n \u) $$
where $\u$ is an arbitrarily chosen positive vector, which may depend on $m$ and
$n$.

\theorem 3.43.

\item{(i)} $\prat\cdot:\Q^+ \to VR$ is well-defined, up to equality.

\item{(ii)} $\forall q:\Q^+\ \forall m,n:\Z^+\ \forall \u\!\apart\!\0\ (q =
\frac mn \imp m\u \isosense n\u \and \prat q = (m\u,n\u))$

\item{(iii)} $\forall q,r:\Q^+\ (\prat q < \prat r \iff q < r)$

\item{(iv)} $\forall q,r:\Q^+\ \prat{q+r} = \prat q + \prat r$

\item{(v)} $\forall q,r:\Q^+\ \prat{qr} = \prat q \prat r$

\item{(vi)} $\prat 1 = \1$

\item{(vii)} $\forall m,n:\Z^+\ \medprat{\frac mn}\inv = \medprat{\frac nm}$

\indentedlayout{

\proof

(i)

Consider any positive integers $m,n$.

\ind For any positive vector $\u$, by theorem~3.31(viii) $m \u \isosense
\u \isosense n \u$, i.e., $(m \u, n \u)$ is a vector ratio.

\ind Consider any positive vectors $\u,\u'$.

\iind By theorem~3.35(vi) $\propB\u\u{\u'}{\u'}$,

\iind so by theorem~3.36(v)
$\propB{(m\u)}{(n\u)}{(m\u')}{(n\u')}$,

\iind i.e., $(m\u,n\u) = (m\u',n\u')$.

\ind This shows that $\medprat{\frac mn}$ does not depend on the choice of
$\u$, up to equality.

This shows that $\prat\cdot:\Q^+ \to VR$ is well-defined, up to equality.

\medbreak

(ii)

Consider any positive rational number $q \equiv \frac kl$, any positive integers
$m,n$, and any positive vector $\u$, such that $q = \frac mn$.

\ind Now $\prat q \equiv (k\v,l\v)$ for some positive vector $\v$.

\ind By theorem~3.31(viii) $k\u \isosense \u \isosense l\u$ and
$kn\u \isosense \u \isosense ln\u$ and $m\u \isosense \u \isosense n\u$ and
$lm\u \isosense \u \isosense ln\u$,

\ind so by theorem~3.32(viii) $k\u \propto l\u$ and $m\u \propto n\u$,

\ind so by theorem~3.36(vi)
$\propB{(k\u)}{(l\u)}{(kn\u)}{(ln\u)}$ and
$\propB{(lm\u)}{(ln\u)}{(m\u)}{(n\u)}$,

\ind so
$$\eqqalign\quad{
\prat q
&= (k\u,l\u) &\text{by part~(i)} \cr
&= (kn\u,ln\u) &\cr
&= (lm\u,ln\u) &\text{since $kn = lm$} \cr
&= (m\u,n\u). &\cr
}$$

This shows that $\forall q:\Q^+\ \forall m,n:\Z^+\ \forall \u\!\apart\!\0\ (q =
\frac mn \imp m\u \isosense n\u \and \prat q = (m\u,n\u))$.

\medbreak

(iii)

Consider any positive rational numbers $q \equiv \frac kl$ and $r \equiv \frac
mn$, where $k,l,m,n:\Z^+$.

\ind Choose a positive vector $\u$.

\ind Now $q \equiv \frac kl = \frac{kn}{ln}$ and $r \equiv \frac mn = \frac
{lm}{ln}$,

\ind so by part~(ii) $kn\u \isosense ln\u$ and $\prat q =
(kn\u,ln\u)$ and and $lm\u \isosense ln\u$ and $\prat r = (lm\u,ln\u)$,

\ind so
$$\eqqalign\quad{
\prat q < \prat r &\iff (kn\u,ln\u) < (lm\u,ln\u) &\cr
&\iff (lm-kn)\u \isosense ln\u &\text{by theorem~3.42(viii)} \cr
&\iff (lm-kn)\u \isosense \u &\text{by theorem~3.31(viii)} \cr
&\iff lm-kn > 0 &\text{by theorem~3.31(viii)} \cr
&\iff q < r. &\cr
}$$

This shows that $\forall q,r:\Q^+\ (\prat q < \prat r \iff q < r)$.

\medbreak

(iv)

Consider any positive rational numbers $q \equiv \frac kl$ and $r \equiv \frac
mn$, where $k,l,m,n:\Z^+$.

\ind Choose a positive vector $\u$.

\ind Now $q \equiv \frac kl = \frac{kn}{ln}$ and $r \equiv \frac
mn = \frac{lm}{ln}$ and $q+r = \frac{kn+lm}{ln}$,

\ind so by part~(ii) $kn\u \isosense ln\u$ and $\prat q =
(kn\u,ln\u)$ and $lm\u \isosense ln\u$ and $\prat r = (lm\u,ln\u)$ and
$\prat{q+r} = ((kn+lm)\u,ln\u)$,

\ind so
$$\eqqalign\quad{
\prat{q+r} &= ((kn+lm)\u,ln\u) &\cr
&= (kn\u,ln\u) + (lm\u,ln\u) &\text{by theorem~3.39(ii)} \cr
&= \prat q + \prat r. &\cr
}$$

This shows that $\forall q,r:\Q^+\ \prat{q+r} = \prat q + \prat r$.

\medbreak

(v)

Consider any positive rational numbers $q \equiv \frac kl$ and $r \equiv \frac
mn$, where $k,l,m,n:\Z^+$.

\ind Choose a positive vector $\u$.

\ind Now $q \equiv \frac kl = \frac{km}{lm}$ and $r \equiv \frac
mn = \frac{lm}{ln}$ and $qr = \frac{km}{ln}$,

\ind so by part~(ii) $km\u \isosense lm\u$ and $\prat q =
(km\u,lm\u)$ and $lm\u \isosense ln\u$ and $\prat r = (lm\u,ln\u)$ and
$\prat{qr} = (km\u,ln\u)$,

\ind so
$$\eqqalign\quad{
\prat{qr} &= (km\u,ln\u) &\cr
&= (km\u,lm\u) \times (lm\u,ln\u)
&\text{by theorem~3.40(ii)}\cr
&= \prat q \prat r. &\cr
}$$

This shows that $\forall q,r:\Q^+\ \prat{qr} = \prat q \prat r$.

\medbreak

(vi) is immediate.

\medbreak

(vii)

Consider any positive integers $m,n$.

\ind Then $\medprat{\frac mn} \equiv (m\u,n\u)$ and $\medprat{\frac
nm} \equiv (n\v,m\v)$, for some positive vectors $\u,\v$.

\ind By part~(i) $\medprat{\frac mn}\inv \equiv (n\u,m\u) =
\medprat{\frac nm}$.

This shows that $\forall m,n:\Z^+\ \medprat{\frac mn}\inv = \medprat{\frac nm}$.
\qed }

\subhead{3.6. Directed vector ratios}
Next we want to extend vector ratios into the negative. We cannot do so by
generalising the concept of vector ratio to pairs $(\u,\v)$ where $\u \propto
\v$, since that would exclude the case of $0$, so we use the same trick as is
usually used to construct integers from natural numbers.

\defn A \i{directed vector ratio} is a pair $(A,B)$ of vector ratios, with
equality, apartness and order relations defined
$$\eqalign{
(A,B) = (C,D) &\iff A+D = B+C \cr
(A,B) \apart (C,D) &\iff A+D \apart B+C \cr
(A,B) < (C,D) &\iff A+D < B+C \cr
(A,B) \le (C,D) &\iff A+D \le B+C
}$$
I shall use the variables $x,y,z$, possibly with subscripts or primes, to range
over directed vector ratios. $DVR$ is the class of directed vector ratios.

\theorem 3.44. $(DVR,=,\apart,<,\le,<)$ is a linearly ordered set.

\indentedlayout{

\proof

\under{$\forall x,y\ \NOT(x < y \and y < x).$} This follows from the same
property of vector ratios.

\medskip

\under{$\forall x,y,z\ (x < z \imp x < y \OR y < z)$}

Consider any directed vector ratios $x\equiv(A,B)$, $y\equiv(C,D)$ and
$z\equiv(E,F)$ such that $x < z$.

\ind Thus $A+F < B+E$,

\ind so by theorem~3.42(iii) $A+D+F < B+D+E$,

\ind so $A+D+F < B+C+F \OR B+C+F < B+D+E$,

\ind so by theorem~3.42(iii) $A+D < B+C \OR C+F < D+E$,

\ind so $x < y \OR y < z$.

This shows that $\forall x,y,z\ (x < z \imp x < y \OR y < z)$.

\medbreak

\under{$\forall x,y\ (x \le y \iff \NOT y < x)$}

\under{$\forall x,y\ (x = y \iff x \le y \and y \le x)$}

\under{$\forall x,y\ (x \apart y \iff x < y \OR y < x)$}

These three follow from the same properties of vector ratios. \qed }

\theorem 3.45.

\item{(i)} $\forall A,B,C\ (A+C,B+C) = (A,B)$

\item{(ii)} $\forall A,C,C'\ (A+C,C) = (A+C',C')$

\indentedlayout{

\proof

(i)

Consider any vector ratios $A,B,C$.

\ind Then $A+C+B = B+C+A$,

\ind so $(A+C,B+C) = (A,B)$.

This shows that $\forall A,B,C\ (A+C,B+C) = (A,B)$.

(ii)

Consider any vector ratios $A,C,C'$.

\ind Then $A+C+C' = C+A+C'$,

\ind so $(A+C,C) = (A+C',C')$.

This shows that $\forall A,C,C'\ (A+C,C) = (A+C',C')$. \qed }

\defn Define a function $+:VR\to DVR$ by
$$ \forall A\ +A \equiv (A+C,C), $$
where $C$ is arbitrarily chosen; by theorem~3.45(ii) the choice does not affect
$+A$, up to equality.

\defn Define a function $-:DVR\to DVR$ by
$$ \forall(A,B):DVR\ -(A,B) \equiv (B,A). $$

\defn Define a directed vector ratio $0\equiv(A,A)$, for some arbitrarily
chosen vector ratio $A$.

\theorem 3.46.

\item{(i)} $\forall A,B\ (+A < +B \iff A < B)$

\item{(ii)} $\forall x,y\ (-x < -y \iff x > y)$

\item{(iii)} $-0 = 0$

\item{(iv)} $\forall A\ 0 < +A$

\item{(v)} $\forall A,B\ (0 < (A,B) \iff B < A)$ and
$\forall A,B\ ((A,B) < 0 \iff A < B)$

\item{(vi)} $\forall x\ (0 < x \iff \exists A\ x=+A)$

\indentedlayout{

\proof

(i)

Consider any vector ratios $A,B$.

\ind Then $+A \equiv (A+A',A')$ and $+B \equiv (B+B',B')$, for some
vector ratios $A',B'$.

\ind By theorem~3.42(iii) $+A < +B \iff A+A'+B' < A'+B+B' \iff A < B$.

This shows that $\forall A,B\ (+A < +B \iff A < B)$.

\medbreak

(ii)

Consider any directed vector ratios $x\equiv(A,B)$ and $y\equiv(C,D)$.

\ind Then $-x \equiv (B,A)$ and $-y \equiv (D,C)$,

\ind so $-x < -y \iff B+C < A+D \iff D+A > C+B \iff x > y$.

This shows that $\forall x,y\ (-x < -y \iff x > y)$.

\medbreak

(iii) is immediate.

\medbreak

(iv)

Consider any vector ratio $A$.

\ind Then $+A \equiv (A+C,C)$ and $0 \equiv (B,B)$, for some vector ratios
$C,B$,

\ind and by theorem~3.42(ii) $B+C < B+A+C$,

\ind so $0 < +A$.

This shows that $\forall A\ 0 < +A$.

\medbreak

(v)

Consider any vector ratios $A$ and $B$.

\ind Now, $0 \equiv (C,C)$, for some vector ratio $C$,

\ind so by theorem~3.42(iii) $0 < (A,B) \iff C+B < C+A \iff B < A$.

This shows that $\forall A,B\ (0 < (A,B) \iff B < A)$.

Similarly $\forall A,B\ ((A,B) < 0 \iff A < B)$.

\medbreak

(vi)

Consider any directed vector ratio $x\equiv (B,C)$.

\ind Suppose $0 < x$.

\iind Then by part~(v) $C < B$,

\iind so choose a vector ratio $A$ such that $C+A = B$.

\iind Now $+A \equiv (A+D,D)$, for some vector ratio $D$,

\iind and by theorem~3.42(iii) $B+D = C+A+D$,

\iind so $x=+A$.

\iind Thus $\exists A\ x=+A$.

\ind This shows that $0 < x \imp \exists A\ x=+A$.

\ind Conversely suppose $\exists A\ x=+A$.

\iind Choose such a $A$.

\iind By part~(iv) $0 < +A = x$.

\ind This shows that $\exists A\ x=+A \imp 0 < x$.

This shows that $\forall x\ (0 < x \iff \exists A\ x=+A)$. \qed }

\defn Define a function $\rat\cdot:\Q\to DVR$ by
$$ \forall q\from\Q\ \rat q \equiv
\cases{
+\prat q &if $q > 0$ \cr
0 &if $q=0$ \cr
-(+\prat{-q}) &if $q < 0$.} $$

\theorem 3.47. $\rat\cdot:(\Q,<)\to (DVR,<)$ is an order monomorphism.

\indentedlayout{

\proof

Consider any $q,r\from\Q$.

\ind Suppose $q,r > 0$.

\iind By theorem~3.46(i) and theorem~3.43(iii),
$\rat q < \rat r \iff \prat q < \prat r \iff q < r$.

\ind This shows that $q,r > 0 \imp (\rat q < \rat r \iff q < r)$.

\ind Suppose $q < 0 < r$.

\iind By theorem~3.46(iv) $0 < +\prat{-q}$ and $0 < +\prat r$,

\iind so by theorem~3.46(ii,iii) $\rat q \equiv -(+\prat{-q}) < -0 = 0 <
+\prat r \equiv \rat r$.

\ind This shows that $q < 0 < r \imp \rat q < \rat r$.

\ind Similarly $r < 0 < q \imp \rat r < \rat q$.

\ind Suppose $q,r < 0$.

\iind Then
$$\eqqalign\quad{
\rat q < \rat r
&\iff +\prat{-q} > +\prat{-r} &\text{by theorem~3.46(ii)}\cr
&\iff \prat{-q} > \prat{-r} &\text{by theorem~3.46(i)}\cr
&\iff -q > -r &\text{by theorem~3.43(iii)}\cr
&\iff q < r. &\cr
}$$

\ind This shows that $q,r < 0 \imp (\rat q < \rat r \iff q < r)$.

\ind Suppose $q = 0 < r$.

\iind By theorem~3.46(iv) $\rat q \equiv 0 < +\prat r \equiv \rat r$.

\ind This shows that $q = 0 < r \imp \rat q < \rat r$.

\ind Similarly $q > 0 = r \imp \rat q > \rat r$.

\ind Suppose $q = 0 > r$.

\iind By theorem~3.46(iv) $0 < +\prat{-r}$,

\iind so by theorem~3.46(ii,iii) $\rat q \equiv 0 = -0 > -(+\prat{-r}) \equiv
\rat r$.

\ind This shows that $q = 0 > r \imp \rat q > \rat r$.

\ind Similarly $q < 0 = r \imp \rat q < \rat r$.

\ind Moreover $q = 0 = r \imp \rat q = \rat r$.

\ind Thus in all cases $\rat q < \rat r \iff q < r$.

This shows that $\forall q,r\from\Q\ (\rat q < \rat r \iff q < r)$,

i.e., $\rat\cdot:(\Q,<)\to (DVR,<)$ is an order monomorphism. \qed }

\defn Define $1 \equiv \rat 1 \equiv +\prat 1 \equiv +\1$.

\defn Define addition and multiplication functions $+,\times:DVR\times DVR \to
DVR$ by
$$ \forall(A,B),(C,D):DVR \ \left\lbrace
\eqalign{
(A,B) + (C,D) &\equiv (A+C,B+D) \cr
(A,B) \times (C,D) &\equiv (A\times C + B\times D, A\times D + B\times C).
}\right. $$
We often write $x+(-y)$ as $x-y$ and $x \times y$ as $xy$.

\theorem 3.48.

\item{(i)} $\forall A,B\ +(A+B) = (+A) + (+B)$

\item{(ii)} $\forall A,B\ (+A)-(+B) = (A,B)$

\item{(iii)} $\forall A,B\ +(A B) = (+A) (+B)$

\indentedlayout{

\proof

(i)

For any vector ratios $A,B$,
$$\eqqalign\quad{
(+A) + (+B) &\equiv (A+A',A') + (B+B',B')
&\text{for some vector ratios $A',B'$} \cr
&\equiv (A+A'+B+B',A'+B') &\cr
&= +(A+B) &\text{by theorem~3.45(ii).} \cr
}$$

\medbreak

(ii)

For any vector ratios $A,B$,
$$\eqqalign\quad{
(+A)-(+B) &\equiv (A+A',A') - (B+B',B') &\text{for some vector ratios
$A',B'$} \cr
&\equiv (A+A',A') + (B',B+B') &\cr
&\equiv (A+A'+B',A'+B+B') &\cr
&= (A,B) &\text{by theorem~3.45(i).}\cr
}$$

\medbreak

(iii)

Consider any vector ratios $A,B$.

\ind Then $+A \equiv (A+A',A')$ and $+B \equiv (B+B',B')$ and $+(A B)
\equiv (A B+C',C')$ for some vector ratios $A',B',C'$,

\ind so
$$\eqqalign{\hskip-150pt}{
(+A) (+B)
&\equiv ((A+A')(B+B')+A' B',\ (A+A') B' + A'(B+B'))
&\cr
&= (A B + A B' + A' B + A' B' + A' B',\
A B' + A' B' + A' B + A' B') &\cr
&= (A B+C',C') &\text{by theorem~3.45(ii)}\cr
&\equiv +(A B). &\cr
}$$

This shows that $\forall A,B\ +(A B) = (+A) (+B)$. \qed }

\theorem 3.49. $(DVR,=,\apart,<,\le,0,1,+,-,\times)$ satisfies the following
conditions, which are sufficient to make it a substantial ordered division
algebra.

\item{($\alpha$)} $\forall x,y\ x+y = y+x$

\item{($\beta$)} $\forall x,y,z\ x+(y+z)=(x+y)+z$

\item{($\gamma$)} $\forall x\ x+0 = x$

\item{($\delta$)} $\forall x\ x+(-x) = 0$

\item{($\epsilon$)} $\forall x,y,z\ (x < y \iff x+z < y+z)$

\item{(1)} $\forall x,y,z\ (x = y \iff x+z = y+z)$

\item{(2)} $\forall x,y,z\ (x = y+z \iff -y + x = z)$

\item{(3)} $\forall x,y\ -(x+y) = (-x) + (-y)$

\item{($\eta$)} $\forall x,y,z\ (xy)z = x(yz)$

\item{($\theta$)} $\forall x,y,z\ (x+y)z = xz + yz$ and
$\forall x,y,z\ z(x+y) = zx + zy$

\item{(4)} $\forall x,y,z\ (x = y \imp xz = yz \and zx = zy)$

\item{(5)} $\forall x\ 0x = 0 = x0$

\item{(6)} $\forall x,y\ x(-y) = -xy = (-x)y$

\item{(7)} $\forall x,y\ (-x)(-y) = xy$

\item{($\iota$)} $\forall x\ 1x = x = x1$

\item{($\kappa$)} $\forall x\ (x \apart 0 \imp \exists y\ xy=1=yx)$

\item{($\lambda$)} $\forall x,y\ (xz < yz \and 0 \le z \imp x < y)$ and
$\forall x,y\ (zx < zy \and 0 \le z \imp x < y)$

\item{(8)} $0 < 1$

\medskip\f
Note that this includes all the conditions for a substantial ordered field, with
the exception of condition~($\zeta$), commutativity of multiplication.

\indentedlayout{

\proof

($\alpha$) follows immediately from theorem~3.39(iv).

\medbreak

($\beta$) follows immediately from theorem~3.39(v).

\medbreak

($\gamma$)

Consider any directed vector ratio $x\equiv(A,B)$.

\ind Now, $0 \equiv (C,C)$, for some vector ratio $C$,

\ind so by theorem~3.45(i) $x+0 \equiv (A+C,B+C) = (A,B) \equiv x$.

This shows that $\forall x\ x+0 = x$.

\medbreak

($\delta$)

Consider any directed vector ratio $x\equiv(A,B)$.

\ind Now, $0 \equiv (C,C)$, for some vector ratio $C$,

\ind and $A+B+C = B+A+C$,

\ind so $x+(-x) = (A+B,B+A) = (C,C) \equiv 0$.

This shows that $\forall x\ x+(-x) = 0$.

\medbreak

($\epsilon$)

Consider any directed vector ratios, $x\equiv(A,B)$, $y\equiv(C,D)$ and
$z\equiv(E,F)$.

\ind Then $x+z = (A+E, B+F)$ and $y+z = (C+E, D+F)$,

\ind so by theorem~3.42(iii) \newline
$x+z < y+z \iff A+E+D+F < B+F+C+E \iff A+D < B+C \iff x < y$.

This shows that $\forall x,y,z\ (x+z < y+z \iff x < y)$.

\medbreak

(1) follows immediately from ($\epsilon$).

\medbreak

(2)

Consider any directed vector ratios, $x,y,z$.

\ind Suppose $x = y+z$.

\iind By (1) and ($\alpha$--$\delta$), $-y + x = -y + y+z = 0 + z = z$.

\ind This shows that $x = y+z \imp -y + x = z$.

\ind Suppose $-y + x = z$.

\iind By (1) and ($\alpha$--$\delta$), $x = 0+x = y + (-y) + x = y + z$.

\ind This shows that $-y + x = z \imp x = y+z$.

This shows that $\forall x,y,z\ (x = y+z \iff -y + x = z)$.

\medbreak

(3)

Consider any directed vector ratios, $x,y$.

\ind Now, $x+y+-(x+y) = 0$,

\ind so, applying (2) twice, $-(x+y) = (-x)+(-y)$.

This shows that $\forall x,y\ -(x+y) = (-x) + (-y)$.

\medbreak

($\eta$)

Consider any directed vector ratios, $x\equiv(A,B)$, $y\equiv(C,D)$ and
$z\equiv(E,F)$.

\ind Then $xy \equiv (A C + B D,\ A D +
B C)$ and $yz \equiv (C E + D F,\ C F + D E)$,

\ind so
$$\hskip-4pt\eqalign{
(xy)z &\equiv
((A C + B D) E +
(A D + B C) F,\
(A C + B D) F +
(A D + B C) E) \cr
&= (A C E + B D E +
A D F + B C F,\
A C F + B D F +
A D E + B C E) \cr
&=(A C E + A D F +
B C F + B D E,\
A C F + A D E +
B C E + B D F) \cr
&=(A (C E + D F) +
B(C F + D E),\
A (C F + D E) +
B(C E + D F)) \cr
&\equiv (A,B) \times (C E + D F,\
C F + D E) \cr&\equiv x(yz).
}$$

This shows that $\forall x,y,z\ (xy)z = x(yz)$.

\medbreak

($\theta$)

Consider any directed vector ratios, $x\equiv(A,B)$, $y\equiv(C,D)$ and
$z\equiv(E,F)$.

\ind Then
$$\eqalign{
(x+y)z &\equiv (A+C,B+D) \times (E,F) \cr
&\equiv ((A+C) E + (B+D) F,\ (A+C) F + (B+D) E) \cr
&= (A E + C E + B F + D F,\ A F + C F + B E + D E) \cr
&= (A E + B F + C E + D F,\ A F + B E + C F + D E) \cr
&\equiv (A E + B F, A F + B E) \ +\ (C E + D F, C F + D E) \cr
&\equiv xz + yz,
}$$

\ind and similarly
$$\eqalign{
z(x+y) &\equiv (E,F) \times (A+C,B+D) \cr
&\equiv (E(A+C) + F(B+D),\ E(B+D) + F(A+C)) \cr
&= (EA + EC + FB + FD,\ EB + ED + FA + FC) \cr
&= (EA + FB + EC + FD,\ EB + FA + ED + FC) \cr
&\equiv (EA + FB, EB + FA) \ +\ (EC + FD, ED + FC) \cr
&\equiv zx + zy.
}$$

This shows that $\forall x,y,z\ (x+y)z = xz + yz$ and $\forall x,y,z\ z(x+y) =
zx + zy$.

\medbreak

(4)

Consider any directed vector ratios, $x\equiv(A,B)$, $y\equiv(C,D)$ and
$z\equiv(E,F)$ such that $x=y$.

\ind Then $A+D = B+C$.

\ind Now, $xz \equiv (AE + BF,\ AF + BE)$ and $yz \equiv (CE + DF,\ CF + DE)$,

\ind and
$$\eqalign{
(AE + BF) + (CF + DE) &= (B+C)F + (A+D)E
\cr&
= (A+D)F + (B+C)E
\cr&
= (AF + BE) + (CE + DF),
}$$

\ind so $xz = yz$.

\ind Similarly $zx \equiv (EA + FB,\ EB + FA)$ and $zy \equiv (EC + FD,\ ED
+ FC)$,

\ind and
$$\eqalign{
(EA + FB) + (ED + FC) &= E(A+D) + F(B+C)
\cr&
= E(B+C) + F(A+D)
\cr&
= (EB + FA) + (EC + FD),
}$$

\ind so $zx = zy$.

This shows that $\forall x,y,z\ (x = y \imp xz = yz \and zx = zy)$.

\medbreak

(5)

Consider any directed vector ratio $x$.

\ind By (4) and ($\gamma,\theta)$, $0x = (0+0)x = 0x + 0x$,

\ind so
$$\eqqalign\quad{
0x &= 0x + 0 &\text{by ($\gamma$)}\cr
&= 0x + 0x + (-0x) &\text{by ($\delta,\beta$)}\cr
&= 0x + (-0x) &\text{by the above and (1)}\cr
&= 0 &\text{by ($\delta$).}\cr
}$$

\ind Similarly, reversing all multiplications, $x0 = 0$.

This shows that $\forall x\ 0x = 0 = x0$.

\medbreak

(6)

Consider any directed vector ratios $x,y$.

\ind Then
$$\eqqalign\quad{
xy + x(-y) &= x(y+(-y)) &\text{by ($\theta$)}\cr
&= x0 &\text{by ($\delta$) and (4)} \cr
&= 0 &\text{by (5)}\cr
}$$

\ind so, by (2) and ($\gamma$), $x(-y) = -xy + 0 = -xy$.

\ind Similarly
$$\eqqalign\quad{
xy + (-x)y &= (x+(-x))y &\text{by ($\theta$)}\cr
&= 0x &\text{by ($\delta$) and (4)} \cr
&= 0 &\text{by (5)}\cr
}$$

\ind so, by (2) and ($\gamma$), ($-x)y = -xy + 0 = -xy$.

This shows that $\forall x,y\ x(-y) = -xy = (-x)y$.

\medbreak

(7)

Consider any directed vector ratios $x,y$.

\ind Then
$$\eqqalign\quad{
x(-y) + (-x)(-y)
&= (x+(-x))(-y) &\text{by ($\theta$)}\cr
&= 0(-y) &\text{by ($\delta$) and (4)}\cr
&= 0 &\text{by (5)}\cr
&= xy + (-xy) &\text{by ($\delta$)}\cr
&= xy + x(-y) &\text{by (6) and (1)}\cr
}$$

\ind so, by (1) and ($\alpha$), $(-x)(-y) = xy$.

This shows that $\forall x,y\ (-x)(-y) = xy$.

\medbreak

($\iota$)

Consider any directed vector ratio, $x\equiv(A,B)$.

\ind Now, $1 \equiv +\1 \equiv (\1 + C,C)$, for some vector ratio $C$, where
$\1 = \prat 1$,

\ind so
$$\eqqalign{}{
1x
&\equiv ((\1 + C) A + C B,\
C A + (\1 + C) B) &\cr
&= (\1 A + C A + C B,\ C A + \1 B + C B) &\cr
&= (\1 A,\ \1 B) &\text{by theorem~3.45(i)}\cr
&= (A,B) &\cr
&\equiv x &\cr
&= x1 &\text{similarly.} \cr
}$$

This shows that $\forall x\ 1x = x = x1$.

\medbreak

($\kappa$)

Consider any directed vector ratio $x > 0$.

\ind By theorem~3.46(vi) choose a vector ratio $A$ such that $x = +A$.

\ind Then
$$\eqqalign\quad{
x(+A\inv) &= (+A)(+A\inv) = +(AA\inv) &\text{by theorem~3.48(iii)}\cr
&= +\1 \equiv \rat 1 \equiv 1, &\cr
}$$

\ind and
$$\eqqalign\quad{
(+A\inv)x &= (+A\inv)(+A) = +(A\inv A) &\text{by theorem~3.48(iii)}\cr
&= +\1 \equiv \rat 1 \equiv 1. &\cr
}$$

\ind Thus $\exists y\ xy=1=yx$.

This shows that $\forall x\ (x > 0 \imp \exists y\ xy=1=yx)$.

Consider any directed vector ratio $x < 0$.

\ind By theorem~3.46(ii,iii) $-x > -0 = 0$,

\ind so by the above choose $z$ such that $(-x)z = 1 = z(-x)$.

\ind By (6), $x(-z) = -xz = (-x)z = 1 = z(-x) = -zx = (-z)x$.

\ind Thus $\exists y\ xy=1=yx$.

This shows that $\forall x\ (x < 0 \imp \exists y\ xy=1=yx)$.

Hence $\forall x\ (x \apart 0 \imp \exists y\ xy=1=yx)$.

\medbreak

($\lambda$)

Consider any directed vector ratios, $x\equiv(A,B)$, $y\equiv(C,D)$ and
$z\equiv(E,F)$ such that $xz < yz$ and $0 \le z$.

\ind Now, $xz \equiv (AE+BF,\ AF+BE)$ and
$yz \equiv (CE+DF,\ CF+DE)$,

\ind so $(AE+BF)+(CF+DE) < (AF+BE)+(CE+DF)$,

\ind so $(A+D)E + (B+C)F < (A+D)F + (B+C)E$,~($*$)

\ind so by theorem~3.42(iv) $(A+D)E < (A+D)F \OR (B+C)F < (B+C)E$,

\ind so by theorem~3.42(v) $E < F \OR F < E$.

\ind But by theorem~3.46(v) $E < F$ would imply $z < 0$, contrary to
hypothesis,

\ind so in fact $F < E$,

\ind so choose a vector ratio $C$ such that $F + C = E$.

\ind Then, by ($*$), $(A+D)(F + C) + (B+C)F < (A+D)F + (B+C)(F +
C)$,

\ind so, by theorem~3.42(iii), $(A+D)C < (B+C)C$,

\ind so by theorem~3.42(v) $A+D < B+C$,

\ind so $x < y$.

This shows that $\forall x,y\ (xz < yz \and 0 \le z \imp x < y)$.

Similarly, reversing all multiplications, $\forall x,y\ (zx < zy \and 0 \le z
\imp x < y)$.

\medbreak

(8)

By theorem~3.47 $0 \equiv \rat 0 < \rat 1 \equiv 1$. \qed }

\defn The ordered division algebra $(DVR,=,\apart,<,\le,0,1,+,-,\times)$ will
be called $\DVR$.

\medbreak\f
The properties of ordered division algebras (theorem~0.8 and theorem~0.23) will
be used tacitly. The \i{inverse} $x\inv$ of any directed vector ratio $x \apart
0$ is defined as usual: see theorem~0.22.

\theorem 3.50. $\forall A\ (+A)\inv = +(A\inv)$

\indentedlayout{

\proof

Consider any vector ratio $A$.

\ind By theorem~3.48(iii), theorem~3.41(v) and theorem~3.46(ii),
$(+A)(+(A\inv)) = +(AA\inv) = +\1 = 1$,

\ind so $(+A)\inv = +(A\inv)$.

This shows that $\forall A\ (+A)\inv = +(A\inv)$. \qed }

\theorem 3.51. $\rat\cdot:\Cal Q\to\DVR$ is the induced monomorphism (see
theorem~0.31).

\indentedlayout{

\proof

There are three conditions to check.

\medbreak

\under{$\forall q,r\from\Q\ (\rat q < \rat r \iff q < r)$}

This is given by theorem 3.47.

\medbreak

\under{$\forall q,r\from\Q\ \rat q + \rat r = \rat{q+r}$}

Consider any rational numbers $q,r$.

\ind Suppose $q,r > 0$.

\iind Then
$$\hskip-14pt\eqqalign{}{
\rat q + \rat r &\equiv (+\prat q) + (+\prat r)
= +(\prat q + \prat r) &\text{by theorem~3.48(i)}\cr
&= +\prat{q+r} &\text{by theorem~3.43(iv), theorem~3.46(i)}\cr
&\equiv \rat{q+r}. &\cr
}$$

\ind This shows that $q,r > 0 \imp \rat q + \rat r = \rat{q+r}$.

\ind Suppose $q,r < 0$.

\iind Then
$$\eqqalign\ {
\rat q + \rat r &\equiv -(+\prat{-q}) + -(+\prat{-r}) &\cr
&= -((+\prat{-q})+(+\prat{-r})) &\text{by theorem~3.49(3)}\cr
&= -(+(\prat{-q}+\prat{-r})) &\text{by theorem~3.48(i), theorem~3.46(ii)}\cr
&= -(+\prat{-q-r}) &\text{by theorem~3.43(iv), theorem~3.46(ii)}\cr
&\equiv \rat{q+r}. &\cr
}$$

\ind This shows that $q,r < 0 \imp \rat q + \rat r = \rat{q+r}$.

\ind Suppose $q < 0 < r$ and $q+r > 0$.

\iind By theorem~3.43(iv), theorem~3.46(i) and theorem~3.48(i), \newline
$+\prat r = +(\prat{-q}+\prat{q+r}) = (+\prat{-q}) + (+\prat{q+r})$,

\iind so, by theorem~3.49(2), $\rat q + \rat r \equiv -(+\prat{-q}) + (+\prat r)
= +\prat{q+r} \equiv \rat{q+r}$.

\ind This shows that $q < 0 < r \and q+r > 0 \imp \rat q + \rat r = \rat{q+r}$.

\ind Suppose $q < 0 < r$ and $q+r < 0$.

\iind By theorem~3.48(i), theorem~3.43(iv) and theorem~3.46(i), \newline
$(+\prat{-q-r}) + (+\prat r) = +(\prat{-q-r}+\prat r) = +\prat{-q}$,

\iind so, by theorem~3.49(2), $-(+\prat{-q}) + (+\prat r) = -(+\prat{-q-r})$,

\iind i.e., $\rat q + \rat r = \rat{q+r}$.

\ind This shows that $q < 0 < r \and q+r < 0 \imp \rat q + \rat r = \rat{q+r}$.

\ind Suppose $q < 0 < r$ and $q+r = 0$.

\iind Then $\rat q + \rat r \equiv -(+\prat{-q}) + (+\prat r)
\equiv -(+\prat r) + (+\prat r) = 0 \equiv \rat{q+r}$.

\ind This shows that $q < 0 < r \and q+r = 0 \imp \rat q + \rat r = \rat{q+r}$.

\ind The above three cases give $q < 0 < r \imp \rat q + \rat r = \rat{q+r}$.

\ind Similarly $r < 0 < q \imp \rat q + \rat r = \rat{q+r}$.

\ind Suppose $q = 0$.

\iind Then $\rat q + \rat r \equiv 0 + \rat r = \rat r = \rat{q+r}$.

\ind This shows that $q = 0 \imp \rat q + \rat r = \rat{q+r}$.

\ind Similarly $r = 0 \imp \rat q + \rat r = \rat{q+r}$.

\ind Thus in all cases $\rat q + \rat r = \rat{q+r}$.

This shows that $\forall q,r\from\Q\ \rat q + \rat r = \rat{q+r}$.

\medbreak

\under{$\forall q,r\from\Q\ \rat q \rat r = \rat{qr}$}

Consider any rational numbers $q,r$.

\ind Suppose $q,r > 0$.

\iind By theorem~3.43(v) and theorem~3.48(iii), \newline
$\rat{qr} \equiv +\prat{qr} = +(\prat q \times \prat r) = (+\prat q) \times
(+\prat r) \equiv \rat q \rat r$.

\ind This shows that $q,r > 0 \imp \rat q \rat r = \rat{qr}$.

\ind Suppose $q,r < 0$.

\iind Then
$$\eqqalign\quad{
\rat{qr} &\equiv +\prat{qr}
= +\prat{(-q)(-r)}
= +(\prat{-q} \times \prat{-r}) &\text{by theorem~3.43(v)}\cr
&= (+\prat{-q}) \times (+\prat{-r}) &\text{by theorem~3.48(iii)}\cr
&= -(+\prat{-q}) \times -(+\prat{-r}) &\text{by theorem~3.49(7)}\cr
&\equiv \rat q \rat r. &\cr
}$$

\ind This shows that $q,r < 0 \imp \rat q \rat r = \rat{qr}$.

\ind Suppose $r < 0 < q$.

\iind Then
$$\eqqalign\quad{
\rat{qr} &\equiv -(+\prat{-qr})
= -(+\prat{q(-r)})
= -(+(\prat q \prat{-r})) &\cr
&\hskip110pt\text{by theorem~3.43(v) and theorem~3.46(ii)} &\cr
&= -(+\prat q \times (+\prat{-r}))
&\hskip-199pt\text{by theorem~3.48(iii) and theorem~3.46(ii)} \cr
&= +\prat q \times -(+\prat{-r})
&\hskip-199pt\text{by theorem~3.49(6)} \cr
&\equiv \rat q \rat r. &\cr
}$$

\ind This shows that $r < 0 < q \imp \rat q \rat r = \rat{qr}$.

\ind Similarly $q < 0 < r \imp \rat q \rat r = \rat{qr}$.

\ind Suppose $q=0$.

\iind By theorem~3.49(5), $\rat{qr} \equiv \rat 0 \equiv 0 = 0 \rat r \equiv
\rat q \rat r$.

\ind This shows that $q=0 \imp \rat q \rat r = \rat{qr}$.

\ind Similarly $r=0 \imp \rat q \rat r = \rat{qr}$.

\ind Thus in all cases $\rat q \rat r = \rat{qr}$.

This shows that $\forall q,r\from\Q\ \rat q \rat r = \rat{qr}$.

\medbreak

Thus $\rat\cdot:\Cal Q\to\DVR$ is an ordered division algebra monomorphism.

By theorem~0.31 it is the only monomorphism, i.e., the induced monomorphism.
\qed}

\theorem 3.52.

\item{(i)} $\forall\u,\v\ (\u \isosense \v \imp \forall m,n:\Z^+\
(\medrat{\frac mn} < +(\u,\v) \iff n\u-m\v \isosense \v))$

\item{(ii)} $\forall\u,\v\ (\u \isosense \v \imp \forall m,n:\Z^+\
(\medrat{\frac mn} > +(\u,\v) \iff m\v-n\u \isosense \v))$

\indentedlayout{

\proof

(i)

Consider any vectors $\u,\v$ such that $\u \isosense \v$.

\ind Then $(\u,\v): VR$ and $+(\u,\v):DVR$.

\ind Consider any positive integers $m,n$.

\iind Then $\medrat{\frac mn} \equiv +\medprat{\frac mn}$,

\iind and by theorem~3.36(vi) $\propB\u\v{n\u}{n\v}$, i.e., $(\u,\v) =
(n\u,n\v)$,

\iind and by theorem~3.31(viii) $m\v, n\v \isosense \v \isosense \u \isosense
n\u$,

\iind so
$$\eqqalign\quad{
\medrat{\tfrac mn} < +(\u,\v)
&\iff \medprat{\tfrac mn} < (\u,\v) &\text{by theorem~3.46(i)} \cr
&\iff (m\v,n\v) < (n\u,n\v) & \cr
&\iff n\u - m\v \isosense n\v &\text{by theorem~3.42(viii)} \cr
&\iff n\u - m\v \isosense \v. & \cr
}$$

\ind This shows that $\forall m,n:\Z^+\ (\medrat{\frac mn} < +(\u,\v) \iff
n\u-m\v \isosense \v)$.

This shows that $\forall\u,\v\ (\u \isosense \v \imp \forall m,n:\Z^+\
(\medrat{\frac mn} < +(\u,\v) \iff n\u-m\v \isosense \v))$.

\medbreak

(ii) is proved similarly. \qed }

\subhead{3.7. Coordinate functions on lines and planes}
Now we use the number system $\DVR$ to set up a coordinate system on the lines
and planes of the geometry.

\defn Given two separate points $a,b$, the \i{coordinate function}
$f:points(ab) \to DVR$ on the line $ab$ is defined by
$$ \forall c\from ab\ \ f(c) \equiv ((\vec ad,\vec ab),(\vec cd,\vec ab)) $$
where $d$ is an arbitrary point on $l$ such that $\vec ad, \vec cd \isosense
\vec ab$. (I shall sometimes call $f$ the coordinate function \i{determined by
$a$ and $b$}, when I want to emphasise its dependence on the points $a,b$.)

\theorem 3.53. For any separate points $a,b$, determining a coordinate
function $f$ on $ab$,

\item{(i)} $f$ is well-defined and independent of the choice of $d$,

\item{(ii)} $f$ is positively bijective,

\item{(iii)} $f(a) = 0$ and $f(b) = 1$,

\item{(iv)} $\forall c,d\from ab\ (\vec cd \isosense \vec ab \imp f(d)-f(c) =
+(\vec cd,\vec ab))$,

\item{(v)} $\forall c_1,d_1,c_2,d_2\from ab\ (\vec{c_1}{d_1} \isosense
\vec{c_2}{d_2} \imp (f(d_1)-f(c_1))(f(d_2)-f(c_2))\inv =
+(\vec{c_1}{d_1},\vec{c_2}{d_2}))$.

\indentedlayout{

\proof

Consider any separate points $a,b$.

\ind Define the line $l \equiv ab$ and the vector $\u \equiv \vec ab \apart
\0$.

\ind (i)

\ind Consider any point $c\from l$.

\iind By theorem~3.31(x) there is a point $d\from l$ such that $\vec ad, \vec cd
\isosense \u$.

\iind Consider any point $d$ satisfying these conditions.

\iiind Then $(\vec ad, \u): VR$ and $(\vec cd,\u): VR$,

\iiind so $((\vec ad, \u),(\vec cd, \u)): DVR$.

\iind This shows that, for any such $d$, $((\vec ad, \u),(\vec cd, \u)):
DVR$.

\iind Consider any points $d,d'\from l$ such that $\vec ad, \vec cd,
\vec a{d'}, \vec c{d'} \isosense \u$.

\iiind By theorem~3.31(x) choose a point $e\from l$ such that $\vec ae, \vec
ce, \vec de, \vec{d'}e \isosense \u$.

\iiind Then
$$\kern-10pt\eqqalign{}{
((\vec ad,\u),(\vec cd,\u))
&= ((\vec ad,\u)+(\vec de,\u),(\vec cd,\u)+(\vec de,\u))
&\text{by theorem~3.45(i)} \cr
&= ((\vec ad+\vec de,\u),(\vec cd+\vec de,\u))
&\text{by theorem~3.39(ii)} \cr
&\equiv ((\vec ae,\u),(\vec ce,\u)) &\cr
&= ((\vec a{d'},\u),(\vec c{d'},\u)) &\text{similarly.}\cr
}$$

\iind This shows that $f(c)$ is independent of the choice of $d$.

\ind This shows that $f$ maps every point of $l$ to a directed vector ratio,
independent of the choice of $d$.

\medbreak

\ind (ii)

\ind Consider any points $c,c'\from l$.

\iind By theorem~3.31(x) choose a point $d\from l$ such that $\vec ad, \vec
cd, \vec{c'}d \isosense \u$.

\iind Then $f(c) = ((\vec ad,\u), (\vec cd,\u))$ and
$f(c') = ((\vec ad,\u), (\vec{c'}d,\u))$,

\iind and by theorem~3.31(v) $\vec ad + \vec{c'}d \isosense \u$ and
$\vec cd + \vec ad \isosense \u$,

\iind and so
$$\eqqalign\ {
c \apart c'
&\iff \vec dc \apart \vec d{c'} &\text{by theorem~3.26(iii)}\cr
&\iff \vec{c'}d \apart \vec cd &\text{by theorem~3.26(v)}\cr
&\iff (\vec{c'}d,\u) \apart (\vec cd,\u) &\text{by theorem~3.38(iv)}\cr
&\iff (\vec ad,\u) + (\vec{c'}d,\u) \apart (\vec cd,\u) +
(\vec ad,\u) &\text{by theorem~3.39(iii,iv)} \cr
&\iff f(c) \apart f(c'). &\cr
}$$

\ind This shows that $\forall c,c'\from l\ (c \apart c' \iff f(c) \apart
f(c'))$, i.e., $f$ respects apartness and is two-to-two.

\medbreak

\ind Consider any directed vector ratio $x \equiv (A,B)$.

\iind By theorem~3.38(iii) choose the vector ratios $\v,\w$ such that $\v,\w
\isosense \u$ and $A = (\v,\u)$ and $B = (\w,\u)$.

\iind By theorem~3.25(i) choose the point $d$ such that $\v = \vec ad$, and
the point $c$ such that $-\w = \vec dc$, i.e., $\w = \vec cd$.

\iind Then $f(c) = ((\vec ad,\u), (\vec cd,\u)) = ((\v,\u),(\w,\u)) = (A,B)
\equiv x$.

\iind By theorem~3.32(viii) $\vec ad, \vec cd \propto \u$,

\iind so by theorem~3.32(xvi) $d \in l$, so $c \in l$.

\iind Thus $\exists c\from l\ f(c) = x$.

\ind This shows that $\forall x:DVR\ \exists c\from l\ f(c) = x$, i.e. $f$ is
surjective.

\ind Thus $f$ is positively bijective.

\medbreak

\ind (iii)

\ind Now, $0 \equiv (A,A)$, for some vector ratio $A$,

\ind and, for some point $d\from l$, $f(a) = ((\vec ad,\u),(\vec ad,\u)) =
(A,A) = 0$, as required.

\ind Also $1 \equiv \rat 1 \equiv +\prat 1 = +\1 = +(\u,\u) \equiv
((\u,\u)+C,C)$, for some vector ratio $C$,

\ind whereas $f(b) \equiv ((\vec ae,\u),(\vec be,\u))$, for some point
$e\from l$ such that $\vec ae, \vec be \isosense \u$,

\ind so by theorem~3.31(v,iii) $\u \isosense \u$ and $\u+\vec be \isosense \u$.

\ind By theorem~3.27(i), $\vec ae \equiv \u + \vec be$,

\ind so $(\vec ae,\u) \equiv (\vec be + \u,\u)$,

\ind so by theorem~3.39(ii) $(\vec ae,\u) + C =
(\vec be,\u) + (\u,\u) + C$,

\ind so $f(b) = 1$, as required.

\medbreak

\ind (iv)

\ind Consider any points $c,d\from l$ such that $\vec cd \isosense \u$.

\iind Choose a point $e\from l$ by theorem~3.31(x) such that $\vec ae, \vec
ce, \vec de \isosense \u$.

\iind Then $\vec de+\vec ae \isosense \u$,

\iind and, by part~(i), $f(c) = ((\vec ae,\u),(\vec ce,\u))$ and
$f(d) = ((\vec ae,\u),(\vec de,\u))$.

\iind So
$$\eqqalign\quad{
f(d)-f(c)
&= ((\vec ae,\u),(\vec de,\u)) + ((\vec ce,\u),(\vec ae,\u)) &\cr
&= ((\vec ae,\u)+(\vec ce,\u),(\vec de,\u)+(\vec ae,\u)) &\cr
&= ((\vec ae+\vec ce,\u),(\vec de+\vec ae,\u)) &\text{by theorem~3.39(ii)} \cr
&\equiv ((\vec ae+\vec cd+\vec de,\u),(\vec de+\vec ae,\u))
&\text{by theorem~3.27(i)} \cr
&= ((\vec cd,\u)+(\vec de+\vec ae,\u),(\vec de+\vec ae,\u))
&\text{by theorem~3.39(ii)} \cr
&= +(\vec cd,\u). &\cr
}$$

\ind This shows that $\forall c,d\from l\ (\vec cd \isosense \u \imp
f(d)-f(c) = +(\vec cd,\u))$.

\medbreak

\ind (v)

\ind Consider any points $c_1,d_1,c_2,d_2\from l$ such that $\vec{c_1}{d_1}
\isosense \vec{c_2}{d_2}$.

\iind Then $\vec{c_1}{d_1}, \vec{c_2}{d_2} \apart \0$, so $c_1 \apart d_1$
and $c_2 \apart d_2$,

\iind so by part~(ii) $f(c_2) \apart f(d_2)$, so $f(d_2)-f(c_2) \apart
\0$.

\iind Also $c_1d_1 = l \preparallel l = ab$, so $\vec{c_1}{d_1} \propto \u$,

\iind so by theorem~3.32(viii) $\vec{c_1}{d_1} \isosense \u \OR \vec{d_1}{c_1}
\isosense \u$.

\iind If $\vec{c_1}{d_1} \isosense \u$ then $\vec{c_2}{d_2} \isosense \u$ and
$$\eqqalign{}{
&(f(d_1)-f(c_1))(f(d_2)-f(c_2))\inv
&\cr
&= +(\vec{c_1}{d_1},\u) \times (+(\vec{c_2}{d_2},\u))\inv
&\text{by part~(iv)} \cr
&= +((\vec{c_1}{d_1},\u) \times (\vec{c_2}{d_2},\u)\inv)
&\text{by theorem~3.48(iii) and theorem~3.50,} \cr
&= +((\vec{c_1}{d_1},\u) \times (\u,\vec{c_2}{d_2}))
&\cr
&= +(\vec{c_1}{d_1},\vec{c_2}{d_2})
&\text{by theorem~3.40(ii).} \cr
}$$
where theorem~3.46(i) has been used freely.

\iind If $\vec{d_1}{c_1} \isosense \u$, then $\vec{d_2}{c_2} \isosense \u$,
and by theorem~3.36(vi)
$\propB{\vec{d_1}{c_1}}{\vec{d_2}{c_2}}{\vec{c_1}{d_1}}{\vec{c_2}{d_2}}$,

\iind so
$$\kern-31pt\eqqalign{}{
(f(d_1)-f(c_1))(f(d_2)-f(c_2))\inv
&= (f(c_1)-f(d_1))(f(c_2)-f(d_2))\inv
&\cr
&= +(\vec{d_1}{c_1},\vec{d_2}{c_2})
&\text{as above}\cr
&= +(\vec{c_1}{d_1},\vec{c_2}{d_2})
&\text{by theorem~3.46(i).}\cr
}$$

\iind So in both cases $(f(d_1)-f(c_1))(f(d_2)-f(c_2))\inv =
+(\vec{c_1}{d_1},\vec{c_2}{d_2})$.

\ind This shows that $\forall c_1,d_1,c_2,d_2\from l\ (\vec{c_1}{d_1} \isosense
\vec{c_2}{d_2} \imp (f(d_1)-f(c_1))(f(d_2)-f(c_2))\inv =
+(\vec{c_1}{d_1},\vec{c_2}{d_2}))$.

This proves the theorem, for any separate $a,b$. \qed }

\theorem 3.54. For any separate points $a,b$, with coordinate function $f$ on
the line $l \equiv ab$,

\item{(i)} $\forall c_1,d_1,c_2,d_2\from l\ (\vec{c_1}{d_1} \apart
\vec{c_2}{d_2} \iff f(d_1)-f(c_1) \apart f(d_2)-f(c_2))$,

\item{(ii)} $\forall c,d,e\from l\ (\vec ac + \vec ad = \vec ae \iff f(c) +
f(d) = f(e))$,

\item{(iii)} $\forall c,c',d,d',e,e'\from l\ (\vec c{c'} + \vec d{d'} = \vec
e{e'} \iff f(c') - f(c) + f(d') - f(d) = f(e') - f(e))$,

\item{(iv)} $\forall c,d\from l\ (\vec cd \isosense \vec ab \iff f(c) <
f(d))$,

\item{(v)} $\forall c_1,d_1,c_2,d_2\from l\ (\vec{c_1}{d_1} \isosense
\vec{c_2}{d_2} \iff (f(c_1) < f(d_1) \and f(c_2) < f(d_2)) \OR (f(d_1) < f(c_1)
\and f(d_2) < f(c_2)))$,

\item{(vi)} $\forall c,d,e\from l\ (\B(c,d,e) \iff f(c) < f(d) < f(e) \OR f(c)
> f(d) > f(e))$.

\indentedlayout{

\proof

Consider any separate points $a,b$, with coordinate function $f$ on the line
$ab$.

\ind Define the line $l \equiv ab$ and the vector $\u \equiv \vec ab$.

\ind (i)

\ind Consider any points $c_1,d_1,c_2,d_2\from l$.

\iind Now $f(c_1) = ((\vec a{c_1'},\u),(\vec{c_1}{c_1'},\u))$
and $f(d_1) = ((\vec a{d_1'},\u),(\vec{d_1}{d_1'},\u))$ and $f(c_2) = ((\vec
a{c_2'},\u),(\vec{c_2}{c_2'},\u))$ and $f(d_2) = ((\vec
a{d_2'},\u),(\vec{d_2}{d_2'},\u))$, for some points $c_1',d_1',c_2',d_2'$, where
$\vec a{c_1'}, \vec{c_1}{c_1'}, \vec a{d_1'}, \vec{d_1}{d_1'},\vec
a{c_2'},\vec{c_2}{c_2'},\vec a{d_2'}, \vec{d_2}{d_2'} \isosense \u$.

\iind Then by theorem~3.31(v) $\vec a{d_1'} + \vec{c_1}{c_1'} +
\vec{d_2}{d_2'} + \vec a{c_2'} \isosense \u$ and $\vec{d_1}{d_1'} + \vec
a{c_1'} + \vec a{d_2'} + \vec{c_2}{c_2'} \isosense \u$,

\iind so
$$\eqqalign{\hskip-35pt}{
&\vec{c_1}{d_1} \apart \vec{c_2}{d_2} &\cr
&\iff \vec a{d_1} - \vec a{c_1} \apart \vec a{d_2} - \vec a{c_2} &\cr
&\iff (\vec a{d_1'} - \vec{d_1}{d_1'}) - (\vec a{c_1'} - \vec{c_1}{c_1'})
\apart (\vec a{d_2'} - \vec{d_2}{d_2'}) - (\vec a{c_2'} - \vec{c_2}{c_2'})
&\cr
&\iff \vec a{d_1'} + \vec{c_1}{c_1'} + \vec{d_2}{d_2'} + \vec a{c_2'}
\apart \vec{d_1}{d_1'} + \vec a{c_1'} + \vec a{d_2'} + \vec{c_2}{c_2'}
&\cr
&\iff (\vec a{d_1'} + \vec{c_1}{c_1'} + \vec{d_2}{d_2'} + \vec a{c_2'}, \u)
&\cr &\phantom{{}\iff{}}
\apart (\vec{d_1}{d_1'} + \vec a{c_1'} + \vec a{d_2'} + \vec{c_2}{c_2'}, \u)
&\text{by theorem~3.38(iv)} \cr
&\iff (\vec a{d_1'}, \u) + (\vec{c_1}{c_1'}, \u) +
(\vec{d_2}{d_2'}, \u) + (\vec a{c_2'}, \u)
&\cr &\phantom{{}\iff{}}
\apart (\vec{d_1}{d_1'}, \u) + (\vec a{c_1'}, \u) + (\vec a{d_2'}, \u)
+ (\vec{c_2}{c_2'}, \u)
&\text{by theorem~3.39(ii)} \cr
&\iff ((\vec a{d_1'}, \u) + (\vec a{c_2'}, \u),
(\vec{d_1}{d_1'}, \u) + (\vec{c_2}{c_2'}, \u))
&\cr &\phantom{{}\iff{}}
\apart ((\vec a{c_1'}, \u)+(\vec a{d_2'}, \u),
(\vec{c_1}{c_1'}, \u)+(\vec{d_2}{d_2'}, \u))
&\text{by definition of $\apart$} \cr
&\iff ((\vec a{d_1'}, \u), (\vec{d_1}{d_1'}, \u)) +
((\vec a{c_2'}, \u), (\vec{c_2}{c_2'}, \u))
&\cr &\phantom{{}\iff{}}
\apart ((\vec a{c_1'}, \u), (\vec{c_1}{c_1'}, \u)) +
((\vec a{d_2'}, \u), (\vec{d_2}{d_2'}, \u))
&\text{by definition of $+$} \cr
&\iff f(d_1)+f(c_2) \apart f(c_1)+f(d_2) &\cr
&\iff f(d_1)-f(c_1) \apart f(d_2)-f(c_2). &\cr
}$$

\ind This shows that $\forall c_1,d_1,c_2,d_2\from l\ (\vec{c_1}{d_1} \apart
\vec{c_2}{d_2} \iff f(d_1)-f(c_1) \apart f(d_2)-f(c_2))$.

\medbreak

\ind (ii)

\ind Consider any points $c,d,e\from l$.

\iind Choose the point $e'$ such that $\vec ad = \vec c{e'}$.

\iind Then $\vec ac + \vec ad = \vec ac + \vec c{e'} \equiv \vec a{e'}$,

\iind and, by part~(i) and theorem~3.53(iii), $f(e')-f(c) = f(d)-f(a) = f(d)$,

\iind so
$$\eqqalign\quad{
\vec ac + \vec ad = \vec ae
&\iff \vec a{e'} = \vec ae &\cr
&\iff e' = e &\text{by theorem~3.26(iii)} \cr
&\iff f(e') = f(e) &\text{by theorem~3.53(ii)} \cr
&\iff f(c) + f(d) = f(e). &\cr
}$$

\ind This shows that $\forall c,d,e\from l\ (\vec ac + \vec ad = \vec ae \iff
f(c) + f(d) = f(e))$.

\medbreak

\ind (iii)

\ind Consider any points $c,c',d,d',e,e'\from l$.

\iind Choose the points $c^*,d^*,e^*$ such that $\vec a{c'} + \vec a{d'} = \vec
a{c^*}$ and $\vec ac + \vec ad = \vec a{d^*}$ and $\vec a{c^*} + \vec ae = \vec
a{e^*}$.

\iind By theorem~3.27(ix) $c^*,d^*,e^* \in l$.

\iind By part~(ii) $f(c')+f(d') = f(c^*)$ and $f(c)+f(d)=f(d^*)$ and
$f(c^*)+f(e) = f(e^*)$.

\iind Then
$$\eqqalign\quad{
\vec c{c'} + \vec d{d'} = \vec e{e'}
&\iff \vec a{c'} - \vec ac + \vec a{d'} - \vec ad = \vec a{e'} - \vec ae &\cr
&\iff \vec a{c'} + \vec a{d'} + \vec ae = \vec ac + \vec ad + \vec a{e'} &\cr
&\iff \vec a{e^*} = \vec a{d^*} + \vec a{e'} &\cr
&\iff f(e^*) = f(d^*) + f(e') &\text{by part~(ii)} \cr
&\iff f(c')+f(d')+f(e) = f(c)+f(d)+f(e') &\cr
&\iff f(c')-f(c)+f(d')-f(d) = f(e')-f(e). &\cr
}$$

\ind This shows that $\forall c,c',d,d',e,e'\from l\ (\vec c{c'} + \vec d{d'}
= \vec e{e'} \iff f(c') - f(c) + f(d') - f(d) = f(e') - f(e))$.

\medbreak

\ind (iv)

\ind Consider any points $c,d\from l$ such that $\vec cd \isosense \u$.

\iind By theorem~3.53(iv) and theorem~3.46(iv), $f(d)-f(c) = +(\vec cd,\u) > 0$,

\iind so $f(c) < f(d)$.

\ind This shows that $\forall c,d\from l\ (\vec cd \isosense \u \imp f(c) <
f(d))$.

\ind Conversely consider any points $c,d\from l$ such that $f(c) < f(d)$.

\iind By theorem~3.53(ii) $c \apart d$,

\iind so $cd = l \preparallel l = ab$, i.e., $\vec cd \propto \u$,

\iind so by theorem~3.32(viii) $\vec cd \isosense \u \OR \vec dc \isosense
\u$.

\iind If $\vec dc \isosense \u$ then by what has just been proved $f(d) <
f(c)$, contrary to hypothesis.

\iind Thus in fact $\vec cd \isosense \u$.

\ind This shows that $\forall c,d\from l\ (f(c) < f(d) \imp \vec cd \isosense
\u)$.

\ind Thus $\forall c,d\from l\ (\vec cd \isosense \u \iff f(c) < f(d))$.

\medbreak

\ind (v)

\ind Consider any points $c_1,d_1,c_2,d_2\from l$ such that $\vec{c_1}{d_1}
\isosense \vec{c_2}{d_2}$.

\iind Then $\vec{c_1}{d_1} \apart \0$, so $c_1 \apart d_1$,

\iind so $c_1d_1 = l \preparallel l = ab$,

\iind so $\vec{c_1}{d_1} \propto \u$,

\iind so by theorem~3.32(viii) $\vec{c_1}{d_1} \isosense \u \OR \vec{d_1}{c_1}
\isosense \u$.

\iind If $\vec{c_1}{d_1} \isosense \u$ then $\vec{c_2}{d_2} \isosense \u$, so
by part~(iv) $f(c_1) < f(d_1)$ and $f(c_2) < f(d_2)$.

\iind If $\vec{d_1}{c_1} \isosense \u$ then $\vec{d_2}{c_2} \isosense
\vec{d_1}{c_1} \isosense \u$, so by part~(iv) $f(d_1) < f(c_1)$ and $f(d_2) <
f(c_2)$.

\iind Thus $(f(c_1) < f(d_1) \and f(c_2) < f(d_2)) \OR
(f(d_1) < f(c_1) \and f(d_2) < f(c_2))$.

\ind This shows that $\forall c_1,d_1,c_2,d_2\from l\ (\vec{c_1}{d_1} \isosense
\vec{c_2}{d_2} \imp (f(c_1) < f(d_1) \and f(c_2) < f(d_2)) \OR
(f(d_1) < f(c_1) \and f(d_2) < f(c_2)))$.

\ind Conversely consider any points $c_1,d_1,c_2,d_2\from l$ such that $f(c_1)
< f(d_1)$ and $f(c_2) < f(d_2)$.

\iind Then by part~(iv) $\vec{c_1}{d_1} \isosense \u \isosense \vec{c_2}{d_2}$.

\ind This shows that $\forall c_1,d_1,c_2,d_2\from l\ (f(c_1) < f(d_1) \and
f(c_2) < f(d_2) \imp \vec{c_1}{d_1} \isosense \vec{c_2}{d_2})$.

\ind Likewise consider any points $c_1,d_1,c_2,d_2\from l$ such that $f(d_1)
< f(c_1)$ and $f(d_2) < f(c_2)$.

\iind Then by part~(iv) $\vec{d_1}{c_1} \isosense \u \isosense \vec{d_2}{c_2}$,

\iind so by theorem~3.31(vii) $\vec{c_1}{d_1} \isosense \vec{c_2}{d_2}$.

\ind This shows that $\forall c_1,d_1,c_2,d_2\from l\ (f(d_1) < f(c_1) \and
f(d_2) < f(c_2) \imp \vec{c_1}{d_1} \isosense \vec{c_2}{d_2})$.

\ind Thus $\forall c_1,d_1,c_2,d_2\from l\ (\vec{c_1}{d_1} \isosense
\vec{c_2}{d_2} \iff (f(c_1) < f(d_1) \and f(c_2) < f(d_2)) \OR
(f(d_1) < f(c_1) \and f(d_2) < f(c_2)))$.

\medbreak

\ind (vi)

\ind For any points $c,d,e\in l$,
$$\eqqalign\quad{
\B(c,d,e)
&\iff \vec cd \isosense \vec de &\text{by theorem~3.31(iv)} \cr
&\iff f(c) < f(d) < f(e) \OR f(c) > f(d) > f(e) &\text{by part~(v).} \cr
}$$

\smallbreak

This proves the theorem, for any separate points $a,b$. \qed }

\theorem 3.55. For any separate points $a,b$, and any separate points
$a',b'$, giving coordinate functions $f$ on $l\equiv ab$ and $f'$ on $l'\equiv
a'b'$,

\item{} $\forall^\# c_1,d_1\from l\ \forall^\# c_2,d_2\from l\ \forall^\#
c_1',d_1'\from l'\ \forall^\# c_2',d_2'\from l'\
(\propB{\vec{c_1}{d_1}}{\vec{c_2}{d_2}}{\vec{c_1'}{d_1'}}{\vec{c_2'}{d_2'}} \iff
\newline (f(d_1)-f(c_1))(f(d_2)-f(c_2))\inv =
(f'(d_1')-f'(c_1'))(f'(d_2')-f'(c_2'))\inv)$.

\indentedlayout{

\proof

We are given $a,b,a',b',l,l',f,f'$ as described.

Define $\u \equiv \vec ab$ and $\u' \equiv \vec{a'}{b'}$.

Abbreviate the desired conclusion
$\propB{\vec{c_1}{d_1}}{\vec{c_2}{d_2}}{\vec{c_1'}{d_1'}}{\vec{c_2'}{d_2'}} \iff
(f(d_1)-f(c_1))(f(d_2)-f(c_2))\inv = (f'(d_1')-f'(c_1'))(f'(d_2')-f'(c_2'))\inv$
to $\CONC$.

We now prove $\CONC$ in the cases where $\vec{c_1}{d_1} \isosense
\vec{c_2}{d_2}$ and $\vec{d_1}{c_1} \isosense \vec{c_2}{d_2}$.

Consider any points $c_1,d_1,c_2,d_2\from l$ and any points
$c_1',d_1',c_2',d_2'\from l'$ such that $\vec{c_1}{d_1} \isosense
\vec{c_2}{d_2}$ and $c_1' \apart d_1'$ and $c_2' \apart d_2'$.

\ind Suppose
$\propB{\vec{c_1}{d_1}}{\vec{c_2}{d_2}}{\vec{c_1'}{d_1'}}{\vec{c_2'}{d_2'}}$.

\iind Then by theorem~3.35(v) $\vec{c_1'}{d_1'} \isosense \vec{c_2'}{d_2'}$,

\iind so $(\vec{c_1}{d_1},\vec{c_2}{d_2}) =
(\vec{c_1'}{d_1'},\vec{c_2'}{d_2'})$ (as vector ratios),

\iind so by theorem~3.46(i) $+(\vec{c_1}{d_1},\vec{c_2}{d_2}) =
+(\vec{c_1'}{d_1'},\vec{c_2'}{d_2'})$ (as directed vector ratios),

\iind so by theorem~3.53(v) $(f(d_1)-f(c_1))(f(d_2)-f(c_2))\inv =
(f'(d_1')-f'(c_1'))(f'(d_2')-f'(c_2'))\inv$.

\ind This shows that
$\propB{\vec{c_1}{d_1}}{\vec{c_2}{d_2}}{\vec{c_1'}{d_1'}}{\vec{c_2'}{d_2'}} \imp
(f(d_1)-f(c_1))(f(d_2)-f(c_2))\inv =
(f'(d_1')-f'(c_1'))(f'(d_2')-f'(c_2'))\inv$.

\ind Conversely suppose $(f(d_1)-f(c_1))(f(d_2)-f(c_2))\inv =
(f'(d_1')-f'(c_1'))(f'(d_2')-f'(c_2'))\inv$.

\iind By theorem~3.53(v) $(f(d_1)-f(c_1))(f(d_2)-f(c_2))\inv =
+(\vec{c_1}{d_1},\vec{c_2}{d_2}) > 0$.

\iind By theorem~3.53(ii) $f'(c_1') \apart f'(d_1')$, i.e.,
$f'(d_1')-f'(c_1') \apart 0$,

\iind so $f'(d_1')-f'(c_1') > 0 \OR f'(d_1')-f'(c_1') < 0$.

\iind If $f'(d_1')-f'(c_1') > 0$ then $(f'(d_2')-f'(c_2'))\inv > 0$, so
$f'(d_2')-f'(c_2') > 0$, so by theorem~3.54(v) $\vec{c_1'}{d_1'} \isosense
\vec{c_2'}{d_2'}$.

\iind Likewise if $f'(d_1')-f'(c_1') < 0$ then $(f'(d_2')-f'(c_2'))\inv < 0$, so
$f'(d_2')-f'(c_2') < 0$, so by theorem~3.54(v) $\vec{c_1'}{d_1'} \isosense
\vec{c_2'}{d_2'}$.

\iind Thus in either case $\vec{c_1'}{d_1'} \isosense \vec{c_2'}{d_2'}$,

\iind so by theorem~3.53(v) $+(\vec{c_1}{d_1},\vec{c_2}{d_2}) =
+(\vec{c_1'}{d_1'},\vec{c_2'}{d_2'})$,

\iind so by theorem~3.46(i) $(\vec{c_1}{d_1},\vec{c_2}{d_2}) =
(\vec{c_1'}{d_1'},\vec{c_2'}{d_2'})$.

\iind which means that
$\propB{\vec{c_1}{d_1}}{\vec{c_2}{d_2}}{\vec{c_1'}{d_1'}}{\vec{c_2'}{d_2'}}$.

\ind This shows that $(f(d_1)-f(c_1))(f(d_2)-f(c_2))\inv =
(f'(d_1')-f'(c_1'))(f'(d_2')-f'(c_2'))\inv \imp
\propB{\vec{c_1}{d_1}}{\vec{c_2}{d_2}}{\vec{c_1'}{d_1'}}{\vec{c_2'}{d_2'}}$.

This shows that $\forall c_1,d_1,c_2,d_2\from l\ \forall
c_1',d_1',c_2',d_2'\from l'\ (\vec{c_1}{d_1} \isosense \vec{c_2}{d_2} \and c_1'
\apart d_1' \and c_2' \apart d_2' \imp \CONC)$.~(1)

\smallskip

Consider any points $c_1,d_1,c_2,d_2\from l$ and any points
$c_1',d_1',c_2',d_2'\from l'$ such that $\vec{d_1}{c_1} \isosense
\vec{c_2}{d_2}$ and $c_1' \apart d_1'$ and $c_2' \apart d_2'$.

\ind Note that by theorem~3.36(v) $\forall\u,\v,\x,\y\ (\propB\u\v\x\y \imp
\propB{(-\u)}\v{(-\x)}\y)$.

\ind So
$$\eqqalign{}{
&\propB{\vec{c_1}{d_1}}{\vec{c_2}{d_2}}{\vec{c_1'}{d_1'}}{\vec{c_2'}{d_2'}}
&\cr
&\iff
\propB{\vec{d_1}{c_1}}{\vec{c_2}{d_2}}{\vec{d_1'}{c_1'}}{\vec{c_2'}{d_2'}}
&\cr
&\iff (f(c_1)-f(d_1))(f(d_2)-f(c_2))\inv
= (f'(c_1')-f'(d_1'))(f'(d_2')-f'(c_2'))\inv
&\text{by (1)}\cr
&\iff (f(d_1)-f(c_1))(f(d_2)-f(c_2))\inv
= (f'(d_1')-f'(c_1'))(f'(d_2')-f'(c_2'))\inv.
&\cr
}$$

This shows that $\forall c_1,d_1,c_2,d_2\from l\ \forall
c_1',d_1',c_2',d_2'\from l'\ (\vec{d_1}{c_1} \isosense \vec{c_2}{d_2} \and c_1'
\apart d_1' \and c_2' \apart d_2' \imp \CONC)$.~(2)

\smallskip

Now we consider the general case.

Consider any points $c_1,d_1,c_2,d_2\from l$ and any points
$c_1',d_1',c_2',d_2'\from l'$ such that $c_1 \apart d_1$ and $c_2 \apart d_2$
and $c_1' \apart d_1'$ and $c_2' \apart d_2'$.

\ind Then $c_1d_1 = l \preparallel l = c_2d_2$, so $\vec{c_1}{d_1} \propto
\vec{c_2}{d_2}$,

\ind so by theorem~3.32(viii) $\vec{c_1}{d_1} \isosense \vec{c_2}{d_2} \OR
\vec{d_1}{c_1} \isosense \vec{c_2}{d_2}$,

\ind and by (1) and (2) $\CONC$ follows in both cases.

This shows that $\forall^\# c_1,d_1\from l\ \forall^\# c_2,d_2\from l\
\forall^\# c_1',d_1'\from l'\ \forall^\# c_2',d_2'\from l_2'\ \CONC$. \qed }

\theorem 3.56. For any line $l$, and any coordinate functions $f,f'$ on $l$
(determined by different pairs of points), there exist $\alpha,\beta:DVR$ such
that $\forall c\from l\ f'(c) = \alpha + f(c)\beta$.

\indentedlayout{

\proof

Consider any line $l$, and any points $a,b,a',b'\from l$ such that $a \apart b$
and $a' \apart b'$.

\ind Define the coordinate function $f$ on $l$ determined by $a$ and $b$, and
the coordinate function $f'$ on $l$ determined by $a'$ and $b'$.

\ind Define $\alpha \equiv f'(a)$ and $\beta \equiv f'(b)-f'(a)$.

\ind Consider any points $c,d\from l$ such that $c \apart d$.

\iind Then $\vec cd \propto \vec ab$,

\iind so by theorem~3.35(ix) $\propB{\vec cd}{\vec ab}{\vec cd}{\vec ab}$,

\iind so by theorem~3.55 $(f(d)-f(c))(f(b)-f(a))\inv =
(f'(d)-f'(c))(f'(b)-f'(a))\inv$,

\iind so $f'(d)-f'(c) = (f(d)-f(c))\beta$.

\ind This shows that $\forall^\# c,d\from l\ f'(d)-f'(c) = (f(d)-f(c))\beta$.

\ind Consider any point $c\from l$.

\iind Then $a \apart c \OR c \apart b$.

\iind Suppose $a \apart c$.

\iiind Then $f'(c)-f'(a) = (f(c)-f(a))\beta$,

\iiind so $f'(c) = \alpha + f(c)\beta$.

\iind This shows that $a \apart c \imp f'(c) = \alpha + f(c)\beta$.

\iind Suppose $c \apart b$.

\iiind Then $f'(c)-f'(b) = (f(c)-f(b))\beta$,

\iiind so $f'(c) = f'(b) + (f(c)-1)\beta = \alpha+\beta + (f(c)-1)\beta
= \alpha + f(c)\beta$.

\iind This shows that $c \apart b \imp f'(c) = \alpha + f(c)\beta$.

\iind Thus in both cases $f'(c) = \alpha + f(c)\beta$.

\ind This shows that $\forall c\from l\ f'(c) = \alpha + f(c)\beta$.

This proves the theorem. \qed }

\theorem 3.57. For any contralinear points $a,b_1,b_2$, defining a plane
$P \equiv ab_1b_2$,

\item{} $\forall c\from P\ \exists!c_1,c_2\ (c_1 \in ab_1 \and c_2 \in ab_2
\and \vec ac = \vec a{c_1} + \vec a{c_2})$.

\indentedlayout{

\proof

Consider any contralinear points $a,b_1,b_2$, defining a plane $P \equiv
ab_1b_2$.

\ind Consider any point $c\in P$.

\iind By theorem~3.8(i) choose the line $l_1$ such that $c \in l_1$ and $ab_2
\preparallel l_1$,

\iind and choose the line $l_2$ such that $c \in l_2$ and $ab_1 \preparallel
l_2$.

\iind By theorem~3.4(xi) $l_1,l_2 \liesin P$,

\iind so since $l_1 \preparallel ab_2 \meets_a ab_1$ theorem~3.4(ix)
gives $l_1 \meets ab_1$,

\iind and since $l_2 \preparallel ab_1 \meets_a ab_2$ theorem~3.4(ix)
gives $l_2 \meets ab_2$,

\iind so choose the points $c_1,c_2$ such that $l_1 \meets_{c_1} ab_1$ and
$l_2 \meets_{c_2} ab_2$.

\iind Since $ab_1 \apart ab_2$ theorem~3.25(xix) gives $\vec a{c_2} =
\vec{c_1}c$,

\iind so $\vec ac \equiv \vec a{c_1} + \vec{c_1}c = \vec a{c_1} + \vec a{c_2}$.

\iind Thus $\exists c_1,c_2\ (c_1 \in ab \and c_2 \in
ab_2 \and \vec ac = \vec a{c_1} + \vec a{c_2})$.

\iind To show uniqueness, consider any points $c_1,c_1' \from ab_1$ and
$c_2,c_2' \from ab_2$ such that $\vec ac = \vec a{c_1} + \vec a{c_2},\, \vec
a{c_1'} + \vec a{c_2'}$.

\iiind Then $\vec{c_1}{c_1'} = \vec a{c_1'} - \vec a{c_1} = \vec a{c_2} - \vec
a{c_2'} = \vec{c_2'}{c_2}$.

\iiind Choose the point $d$ such that $\vec ad = \vec{c_1}{c_1'},\,
\vec{c_2'}{c_2}$.

\iiind By theorem~3.25(iii) $d \in ab_1,ab_2$,

\iiind but $ab_1 \meets_a ab_2$, so $d = a$,

\iiind so by theorem~3.25(iii) $c_1=c_1'$ and $c_2=c_2'$.

\iind Thus shows that $\exists^{\le1} c_1,c_2\ (c_1 \in ab_1 \and c_2 \in ab_2
\and \vec ac = \vec a{c_1} + \vec a{c_2})$.

\iind Thus $\exists!c_1,c_2\ (c_1 \in ab_1 \and c_2 \in ab_2 \and \vec ac =
\vec a{c_1} + \vec a{c_2})$.

\ind This shows that $\forall c\from P\ \exists!c_1,c_2\ (c_1 \in ab_1 \and c_2
\in ab_2 \and \vec ac = \vec a{c_1} + \vec a{c_2})$.

This proves the theorem. \qed }

\defn For any contralinear points $a,b_1,b_2$, the \i{coordinate function}
$f:points(P) \to DVR^2$ on the plane $P \equiv ab_1b_2$ is defined by
$$ \forall c\from P\ \ f(c) \equiv (f_1(c_1),f_2(c_2)) $$
where $c_1,c_2$ are the two points given by the previous theorem and $f_1,f_2$
are the coordinate functions on the lines $ab_1,ab_2$.

\theorem 3.58. For any contralinear points $a,b_1,b_2$, giving a coordinate
function $f:points(P)\to DVR^2$ on the plane $P \equiv ab_1b_2$,

\item{(i)} $f$ is positively bijective,

\item{(ii)} $f(a) = (0,0)$ and $f(b_1) = (1,0)$ and $f(b_2) = (0,1)$.

\indentedlayout{

\proof

Consider any contralinear points $a,b_1,b_2$, giving a coordinate function
$f:points(P)\to DVR^2$ on the plane $P\equiv ab_1b_2$.

\ind Define the coordinate functions $f_1,f_2$ on the lines $ab_1,ab_2$.

\ind (i)

\ind Consider any points $c,d\from P$.

\iind Thus $f(c) \equiv (f_1(c_1),f_2(c_2))$ and $f(d) \equiv
(f_1(d_1),f_2(d_2))$, where $c_1,d_1 \in ab_1$ and $c_2,d_2 \in ab_2$ and $\vec
ac = \vec a{c_1}+\vec a{c_2}$ and $\vec ad = \vec a{d_1}+\vec a{d_2}$.

\iind Choose the points $e,f$ such that $\vec ae = \vec{d_1}{c_1}$ and $\vec
af = \vec{c_2}{d_2}$.

\iind By theorem~3.25(xiii) $e \in ab_1$ and $f \in ab_2$.

\iind If $e \apart f$ then $e \apart a \OR a \apart f$.

\iind Conversely suppose $e \apart a$.

\iiind Since $ab_1 \meets_a ab_2$ and $e \in ab_1$ this gives $e \out ab_2$,

\iiind so since $f \in ab_2$ this gives $e \apart f$.

\iind This shows that $e \apart a \imp e \apart f$.

\iind Similarly $f \apart a \imp e \apart f$.

\iind Thus $e \apart f \iff e \apart a \OR f \apart a$.

\iind Then
$$\eqqalign{\kern-50pt}{
c \apart d
&\iff \vec ac \apart \vec ad &\text{by theorem~3.26(iii)} \cr
&\iff \vec a{c_1}+\vec a{c_2} \apart \vec a{d_1}+\vec a{d_2}
\,\iff\, \vec{d_1}{c_1} \apart \vec{c_2}{d_2}
\,\iff\, \vec ae \apart \vec af &\cr
&\iff e \apart f &\text{by theorem~3.26(iii)} \cr
&\iff e \apart a \OR f \apart a &\text{as just shown} \cr
&\iff c_1 \apart d_1 \OR c_2 \apart d_2 &\text{by theorem~3.25(iii)} \cr
&\iff f_1(c_1) \apart f_1(d_1) \OR f_2(c_2) \apart f_2(d_2)
&\text{by theorem~3.53(ii)} \cr
&\iff f(c) \apart f(d). &\cr
}$$

\ind This shows that $f$ respects apartness and is two-to-two.

\smallskip

\ind Consider any directed vector ratios $x_1,x_2$.

\iind Choose points $c_1 = f_1\inv(x_1) \in ab_1$ and $c_2 = f_2\inv(x_2) \in
ab_2$,

\iind and the point $c$ such that $\vec ac = \vec a{c_1} + \vec a{c_2}$.

\iind By theorem~3.27(x) $c \in P$,

\iind and $f(c) \equiv (f_1(c_1),f_2(c_2)) = (x_1,x_2)$.

\iind Thus $\exists c\from P\ f(c) = (x_1,x_2)$.

\ind This shows that $\forall(x_1,x_2):DVR^2\ \exists c\from P\ f(c) =
(x_1,x_2)$, i.e., $f$ is surjective.

\ind Thus $f$ is positively bijective.

\medbreak

\ind (ii)

\ind Now $\vec aa = \vec aa + \vec aa$,

\ind so by theorem~3.53(iii) $f(a) = (f_1(a),f_2(a)) = (0,0)$.

\ind Similarly $\vec a{b_1} = \vec a{b_1} + \vec aa$,

\ind so $f(b_1) = (f_1(b_1),f_2(a)) = (1,0)$;

\ind and $\vec a{b_2} = \vec aa + \vec a{b_2}$,

\ind so $f(b_2) = (f_1(a),f_2(b_2)) = (0,1)$.

This proves the theorem. \qed }

\subhead{3.8. Coordinate frames, projections and coordinate functions}
Next we extend our coordinate systems to the whole three-dimensional space,
using an arbitrary set of affine axes.

\defn A \i{coordinate frame} is a contraplanar quadruple of points
$(a,b_1,b_2,b_3)$.

\medskip\f
We may call this an \i{affine} coordinate frame, to distinguish it from the
orthogonal and orthonormal coordinate frames to be introduced in \S4.5.
In any coordinate frame $(a,b_1,b_2,b_3)$, the \i{origin} is the point $a$, the
\i{coordinate axes} are the lines $ab_1$, $ab_2$, $ab_3$, and the \i{coordinate
planes} are $ab_2b_3$, $ab_3b_1$, $ab_1b_2$ (in that order).

\medskip\f
Axiom 1.11 states that there exists a coordinate frame.

\theorem 3.59. For any coordinate frame $(a,b_1,b_2,b_3)$, with coordinate
axes $l_1,l_2,l_3$ and coordinate planes $P_1,P_2,P_3$,

\item{(i)} $P_1 \meets_a l_1$ and $P_2 \meets_a l_2$ and $P_3 \meets_a l_3$,

\item{(ii)} $P_1 \meets_{l_2} P_3$ and $P_2 \meets_{l_3} P_1$ and $P_3
\meets_{l_1} P_2$.

\indentedlayout{

\proof

Consider any coordinate frame $(a,b_1,b_2,b_3)$, with coordinate axes $l_1
\equiv ab_1$, $l_2 \equiv ab_2$, $l_3 \equiv ab_3$ and coordinate planes $P_1
\equiv ab_2b_3$, $P_2 \equiv ab_3b_1$, $P_3 \equiv ab_1b_2$.

\ind (i)

\ind Then $b_1 \in l_1$ and $b_2 \in l_2$ and $b_3 \in l_3$,

\ind but since $a,b_1,b_2,b_3$ are contraplanar $b_1 \out P_1$ and $b_2 \out
P_2$ and $b_3 \out P_3$,

\ind so $l_1 \liesout P_1$ and $l_2 \liesout P_2$ and $l_3 \liesout P_3$,

\ind so $P_1 \meets_a l_1$ and $P_2 \meets_a l_2$ and $P_3 \meets_a l_3$.

\medbreak

\ind (ii)

\ind Since $b_3 \in P_1$ but $b_3 \out P_3$ we have $P_1 \apart P_3$,

\ind and similarly $P_2 \apart P_1$ and $P_3 \apart P_2$.

\ind Also $l_2 \liesin P_1,P_3$ and $l_3 \liesin P_2,P_1$ and $l_1 \liesin
P_3,P_2$.

\ind So $P_1 \meets_{l_2} P_3$ and $P_2 \meets_{l_3} P_1$ and $P_3
\meets_{l_1} P_2$.

This proves the theorem, for all coordinate frames. \qed }

\theorem 3.60. For any coordinate frame $(a,b_1,b_2,b_3)$, with coordinate
axes $l_1,l_2,l_3$ and coordinate planes $P_1,P_2,P_3$, and any point $c$, there
exist unique planes $Q_1,Q_2,Q_3$ and unique lines $m_1,m_2,m_3$ such that

\item{(i)} $c \in Q_1,Q_2,Q_3$ and $P_1 \preparallel Q_1$ and $P_2 \preparallel
Q_2$ and $P_3 \preparallel Q_3$ and $Q_1 \meets l_1$ and $Q_2 \meets l_2$ and
$Q_3 \meets l_3$,

\item{(ii)} $c \in m_1,m_2,m_3$ and $l_1 \preparallel m_1$ and $l_2
\preparallel m_2$ and $l_3 \preparallel m_3$ and $P_1 \meets m_1$ and $P_2
\meets m_2$ and $P_3 \meets m_3$,

\item{(iii)} $P_1 \meets Q_2,Q_3$ and $P_2 \meets Q_3,Q_1$ and $P_3 \meets
Q_1,Q_2$,

\item{(iv)} $m_1 \meets_c m_2$ and $m_2 \meets_c m_3$ and $m_3 \meets_c m_1$,

\item{(v)} $Q_1 \meets_c m_1$ and $Q_2 \meets_c m_2$ and $Q_3 \meets_c m_3$,

\item{(vi)} $Q_1 \meets_{m_2} Q_3$ and $Q_2 \meets_{m_3} Q_1$ and
$Q_3 \meets_{m_1} Q_2$.

\indentedlayout{

\proof

Consider any coordinate frame $(a,b_1,b_2,b_3)$, with coordinate axes
$l_1,l_2,l_3$ and coordinate planes $P_1,P_2,P_3$, and any point $c$.

\ind By theorem~3.8(ii) choose the planes $Q_1,Q_2,Q_3$ such that $c \in
Q_1,Q_2,Q_3$ and $P_1 \preparallel Q_1$ and $P_2 \preparallel Q_2$ and $P_3
\preparallel Q_3$. (This is already enough to determine $Q_1,Q_2,Q_3$ uniquely.)

\ind By theorem~3.8(i) choose the lines $m_1,m_2,m_3$ such that $c \in
m_1,m_2,m_3$ and $l_1 \preparallel m_1$ and $l_2 \preparallel m_2$ and $l_3
\preparallel m_3$. (This is already enough to determine $m_1,m_2,m_3$ uniquely.)

\ind (i)

\ind Since $Q_1 \preparallel P_1 \meets_a l_1$ theorem~3.5(vi) gives $Q_1
\meets l_1$,

\ind and similarly $Q_2 \meets l_2$ and $Q_3 \meets l_3$.

\medbreak

\ind (ii)

\ind Since $P_1 \meets_a l_1 \preparallel m_1$ theorem~3.4(viii) gives $P_1
\meets m_1$.

\ind Similarly $P_2 \meets m_2$ and $P_3 \meets m_3$.

\medbreak

\ind (iii)

\ind Since $P_1 \meets_{l_3} P_2 \preparallel Q_2$ theorem~3.5(vii) gives $P_1
\meets Q_2$.

\ind Similarly for the others.

\medbreak

\ind (iv)

\ind Since $m_1 \preparallel l_1 \meets_a l_2 \preparallel m_2$ theorem~3.4(x)
gives $m_1 \apart m_2$,

\ind so since $c \in m_1,m_2$ this gives $m_1 \meets_c m_2$.

\ind Similarly $m_2 \meets_c m_3$ and $m_3 \meets_c m_1$.

\medbreak

\ind (v)

\ind Since $Q_1 \meets l_1 \preparallel m_1$ theorem~3.4(viii) gives $Q_1
\meets m_1$.

\ind But $c \in Q_1,m_1$, so in fact $Q_1 \meets_c m_1$.

\ind Similarly $Q_2 \meets_c m_2$ and $Q_3 \meets_c m_3$.

\medbreak

\ind (vi)

\ind Since $Q_1 \meets P_3 \preparallel Q_3$ theorem~3.5(vii) gives $Q_1
\meets Q_3$.

\ind Since $l_2 \liesin P_1 \preparallel Q_1$ theorem~3.6(vii) gives $Q_1
\preparallel l_2$,

\ind so since $l_2 \preparallel m_2$ theorem~3.6(vi) gives $Q_1 \preparallel
m_2$,

\ind so since $c \in Q_1,m_2$ theorem~3.6(ix) gives $m_2 \liesin Q_1$.

\ind Similarly $m_2 \liesin Q_3$.

\ind Thus $Q_1 \meets_{m_2} Q_3$.

\ind Similarly $Q_2 \meets_{m_3} Q_1$ and $Q_3 \meets_{m_1} Q_2$.

This proves the theorem, for all coordinate frames. \qed }

\theorem 3.61. For any coordinate frame $(a,b_1,b_2,b_3)$, with coordinate
axes $l_1,l_2,l_3$ and coordinate planes $P_1,P_2,P_3$,

\item{(i)} $\forall Q\ Q \meets l_1;l_2;l_3$

\item{(ii)} $\forall m\ P_1;P_2;P_3 \meets m$

\indentedlayout{

\proof

Consider any coordinate frame $(a,b_1,b_2,b_3)$, with coordinate axes
$l_1,l_2,l_3$ and coordinate planes $P_1,P_2,P_3$.

\ind (i)

\ind Consider any plane $Q$.

\iind By theorem~3.59(i) $P_1 \meets l_1$,

\iind so by theorem~3.1(v) $P_1 \meets Q \OR Q \meets l_1$.

\iind Suppose $P_1 \meets Q$.

\iiind Since $l_2,l_3 \liesin P_1$ and $l_2 \meets l_3$ theorem~3.1(vi) gives $Q
\meets l_2;l_3$.

\iind This shows that $P_1 \meets Q \imp Q \meets l_2;l_3$.

\iind Thus $Q \meets l_1;l_2;l_3$.

\ind This shows that $\forall Q\ Q \meets l_1;l_2;l_3$.

\medbreak

\ind (ii)

\ind Consider any line $m$.

\iind By theorem~3.8(i) choose the line $n$ such that $a \in n$ and $m
\preparallel n$.

\iind Choose a point $c\in n$ such that $c \apart a$.

\iind Since $P_1 \meets_a l_1$ this gives $c \out P_1 \OR c \out l_1$.

\iind Since $P_3 \meets_{l_1} P_2$ this gives $c \out P_1;P_2;P_3$,

\iind so $n \liesout P_1;P_2;P_3$,

\iind so $P_1;P_2;P_3 \meets_a n$,

\iind so by theorem~3.4(viii) $P_1;P_2;P_3 \meets m$.

\ind This shows that $\forall m\ P_1;P_2;P_3 \meets m$.

\smallskip

This proves the theorem. \qed }

\theorem 3.62. For any coordinate frame $(a,b_1,b_2,b_3)$, with coordinate
axes $l_1,l_2,l_3$ and coordinate planes $P_1,P_2,P_3$,

\item{} $\forall c,d\ \forall Q_1,R_1\ \forall c_1,d_1\ (P_1 \preparallel
Q_1,R_1 \and c \in Q_1 \and d \in R_1 \and Q_1 \meets_{c_1} l_1 \and R_1
\meets_{d_1} l_1 \imp (c_1 \apart d_1 \iff c \out R_1 \iff d \out Q_1 \iff Q_1
\apart R_1))$.

\smallskip\f
The same holds for the other two dimensions, 2 and 3.

\indentedlayout{

\proof

Consider any coordinate frame $(a,b_1,b_2,b_3)$, with coordinate axes
$l_1,l_2,l_3$ and coordinate planes $P_1,P_2,P_3$.

\ind Consider any points $c,d$, any planes $Q_1,R_1$, and any points $c_1,d_1$,
such that $P_1 \preparallel Q_1,R_1$ and $c \in Q_1$ and $d \in R_1$ and $Q_1
\meets_{c_1} l_1$ and $R_1 \meets_{d_1} l_1$.

\iind Suppose $c_1 \apart d_1$.

\iiind Since $R_1 \meets_{d_1} l_1$ we have $c_1 \out R_1$,

\iiind so $Q_1 \apart R_1$.

\iind This shows that $c_1 \apart d_1 \imp Q_1 \apart R_1$.

\iind It is immediate that $c \out R_1 \OR d \out Q_1 \imp Q_1 \apart R_1$.

\iind Suppose $Q_1 \apart R_1$.

\iiind Then by theorem~3.5(iv) $Q_1 \parallel R_1$,

\iiind so $c_1 \apart d_1$ and $c \out R_1$ and $d \out Q_1$.

\iind This shows that $Q_1 \apart R_1 \imp c_1 \apart d_1 \and c \out R_1 \and
d \out Q_1$.

\iind Thus $c_1 \apart d_1 \iff c \out R_1 \iff d \out Q_1 \iff Q_1 \apart
R_1$.

\ind This shows that $\forall c,d\ \forall Q_1,R_1\ \forall c_1,d_1\ (P_1
\preparallel Q_1,R_1 \and c \in Q_1 \and d \in R_1 \and Q_1 \meets_{c_1} l_1
\and R_1 \meets_{d_1} l_1 \imp (c_1 \apart d_1 \iff c \out R_1 \iff d \out Q_1
\iff Q_1 \apart R_1))$.

\medbreak

\ind The same applies for the 2 and 3 dimensions.

This proves the theorem, for all coordinate frames. \qed }

\defn Given any coordinate frame $(a,b_1,b_2,b_3)$, with coordinate axes
$l_1,l_2,l_3$, define \i{projection} functions $\pi_1:\P\to points(l_1)$ and
$\pi_2:\P\to points(l_2)$ and $\pi_3:\P\to points(l_3)$ by
$$ \forall c\ (\pi_1(c) = c_1 \and \pi_2(c) = c_2 \and \pi_3(c) = c_3) $$
and define $\pi:\P\to points(ab_1) \times points(ab_2) \times points(ab_3)$ by
$$ \forall c\ \pi(c) = (c_1,c_2,c_3) $$
where $Q_1 \meets_{c_1} l_1$ and $Q_2 \meets_{c_2} l_2$ and $Q_3 \meets_{c_3}
l_3$, for the planes $Q_1,Q_2,Q_3$ given by theorem~3.60. The points
$c_1,c_2,c_3$ are called the \i{projections} of $c$ relative to the coordinate
frame.

\theorem 3.63. For any coordinate frame $(a,b_1,b_2,b_3)$,

\item{(i)} $\forall i:\{1,2,3\}\ \forall m\ \forall c,d,e,f\from m\ (\pi_i(c)
\apart \pi_i(d) \and \pi_i(e) \apart \pi_i(f) \imp \newline
\propB{\vec cd}{\vec ef}{\vec{\pi_i(c)}{\pi_i(d)}}{\vec{\pi_i(e)}{\pi_i(f)}})$

\item{(ii)} $\forall i,j:\{1,2,3\}\ \forall m\ \forall c,d,e,f\from m\
(\pi_i(c) \apart \pi_i(d) \and \pi_i(e) \apart \pi_i(f) \and \pi_j(c) \apart
\pi_j(d) \and \pi_j(e) \apart \pi_j(f) \imp
\propB{\vec{\pi_i(c)}{\pi_i(d)}}{\vec{\pi_i(e)}{\pi_i(f)}}
{\vec{\pi_j(c)}{\pi_j(d)}}{\vec{\pi_j(e)}{\pi_j(f)}}) $

\indentedlayout{

\proof

Consider any coordinate frame $(a,b_1,b_2,b_3)$, with coordinate axes
$l_1,l_2,l_3$ and coordinate planes $P_1,P_2,P_3$.

\ind (i)

\ind Consider any $i:\{1,2,3\}$, any line $m$, and any points $c,d,e,f\from m$
such that $\pi_i(c) \apart \pi_i(d)$ and $\pi_i(e) \apart \pi_i(f)$.

\iind By theorem~3.60(i) choose the planes $Q,R,S,T$ such that $c \in Q$ and $d
\in R$ and $e \in S$ and $f \in T$ and $P_i \preparallel Q,R,S,T$ and $Q
\meets_{\pi_i(c)} l_i$ and $R \meets_{\pi_i(d)} l_i$ and $S \meets_{\pi_i(e)}
l_i$ and $T \meets_{\pi_i(f)} l_i$.

\iind By theorem~3.9(i) $c \apart d$ and $e \apart f$ and $Q \meets m$,

\iind so $m \liesout Q$,

\iind so by theorem~3.37(vi)
$\propB{\vec cd}{\vec ef}{\vec{\pi_i(c)}{\pi_i(d)}}{\vec{\pi_i(e)}{\pi_i(f)}}$.

\ind This shows that
$\forall i:\{1,2,3\}\ \forall m\ \forall c,d,e,f\from m\ (\pi_i(c) \apart
\pi_i(d) \and \pi_i(e) \apart \pi_i(f) \imp \propB{\vec cd}{\vec
ef}{\vec{\pi_i(c)}{\pi_i(d)}}{\vec{\pi_i(e)}{\pi_i(f)}})$.

\medbreak

\ind (ii) follows from part~(i) and theorem~3.35(x,xi).

This proves the theorem. \qed }

\theorem 3.64. For any coordinate frame $(a,b_1,b_2,b_3)$, with coordinate
axes $l_1,l_2,l_3$ and coordinate planes $P_1,P_2,P_3$,

\item{(i)} $\forall c\ \forall c_1\from l_1\ \forall c_2\from l_2\ \forall
c_3\from l_3\ (\pi(c) = (c_1,c_2,c_3) \iff \vec ac = \vec a{c_1} + \vec a{c_2} +
\vec a{c_3})$,

\item{(ii)} $\forall c_1,d_1\from l_1\ \forall c_2,d_2 \from l_2\ \forall
c_3,d_3\from l_3\ (\vec a{c_1} + \vec a{c_2} + \vec a{c_3} \apart \vec a{d_1} +
\vec a{d_2} + \vec a{d_3} \iff c_1 \apart d_1 \OR c_2 \apart d_2 \OR c_3 \apart
d_3)$,

\item{(iii)} $\pi:\P\to points(l_1) \times points(l_2) \times points(l_3)$ is
a positive bijection,

\item{(iv)} $\pi(a) = (a,a,a)$ and $\pi(b_1) = (b_1,a,a)$ and $\pi(b_2) =
(a,b_2,a)$ and $\pi(b_3) = (a,a,b_3)$,

\item{(v)} $\forall i\from\set{1,2,3}\ \forall l\ \forall c,d\from l\ (P_i
\meets l \and c \apart d \iff \pi_i(c) \apart \pi_i(d))$,

\item{(vi)} $\forall i\from\set{1,2,3}\ \forall l\ \forall c,d,e\from l\ (P_i
\meets l \and \B(c,d,e) \iff \B(\pi_i(c),\pi_i(d),\pi_i(e)))$.

\indentedlayout{

\proof

(i)

First we prove the statement, from left to right, subject to the restriction $c
\out P_1,P_2,P_3$.

Consider any coordinate frame $(a,b_1,b_2,b_3)$, with coordinate axes
$l_1,l_2,l_3$ and coordinate planes $P_1,P_2,P_3$, and any point $c \out
P_1,P_2,P_3$, with projections $c_1,c_2,c_3$.

\ind By theorem~3.60 choose the planes $Q_1,Q_2,Q_3$ such that $P_1
\preparallel Q_1$ and $P_2 \preparallel Q_2$ and $P_3 \preparallel Q_3$
and $c \in Q_1,Q_2,Q_3$ and $Q_1 \meets_{c_1} l_1$ and $Q_2 \meets_{c_2} l_2$
and $Q_3 \meets_{c_3} l_3$.

\ind Since $c \out P_1,P_2,P_3$ we have $P_1 \apart Q_1$ and $P_2 \apart Q_2$
and $P_3 \apart Q_3$,

\ind so by theorem~3.5(iv) $P_1 \parallel Q_1$ and $P_2 \parallel Q_2$
and $P_3 \parallel Q_3$.

\ind Since $c_1 \in l_1 \liesin P_3$ and $c \out P_3$ we have $c
\apart c_1$,

\ind and similarly $c \apart c_2,c_3$.

\ind Since $a \in P_1$ and $c_1 \in Q_1$ we must have $a \out Q_1$ and $a \apart
c_1$,

\ind and similarly $a \out Q_2,Q_3$ and $a \apart c_2,c_3$.

\ind Now $c \out P_2 \contains l_3$,

\ind so by axiom~3.1 choose a line $m$ such that $c \in m$ and $l_3
\parallel m$.

\ind Then $P_3 \meets_a l_3 \parallel m$,

\ind so by theorem~3.2(vi) $P_3 \meets m$,

\ind so choose the point $d$ such that $P_3 \meets_d m$.

\ind Since $c \in m$ and $c \out P_2$ we have $m \liesout P_2$,

\ind so since $l_3 \liesin P_2$ and $l_3 \parallel m$ theorem~2.36(ix)
gives $P_2 \parallel m$,

\ind so $d \out P_2$,

\ind so since $a,c_1 \in l_1 \liesin P_2$ this gives $d \apart a,c_1$.

\ind Similarly (swapping $b_1 \leftrightarrow b_2$) $P_1 \parallel m$
and $d \apart c_2$.

\ind Also since $d \in P_3$ and $c \out P_3$ we have $d \apart c$.

\ind Since $P_1 \parallel Q_1, m$ and $c \in Q_1,m$ theorem~3.3(iv) gives
$m \liesin Q_1$,

\ind so $d \in m \liesin Q_1$,

\ind so $c_1d \liesin Q_1$;

\ind we also have $c_1d \liesin P_3$;

\ind and since $c \in Q_1$ and $c \out P_3$ we have $Q_1 \apart P_3$;

\ind all this gives $Q_1 \meets_{c_1d} P_3$.

\ind By theorem~3.59(ii) $P_1 \meets_{l_2} P_3$.

\ind Then since $P_1 \parallel Q_1$ theorem~2.36(vi) gives $l_2 \parallel
c_1d$.

\ind Since $l_2 = ac_2$ we may rewrite this as $ac_2 \parallel c_1d$.

\ind Similarly (swapping $b_1,c_1 \leftrightarrow b_2,c_2$) we show $ac_1
\parallel c_2d$.

\ind This establishes that $\vec a{c_2} \congA \vec{c_1}d$,

\ind so $\vec a{c_2} = \vec{c_1}d$.

\ind Since $l_3 \parallel m$ choose a plane $Q$ such that $l_3,m \liesin Q$.

\ind Then $a,c_3,c,d \in Q$,

\ind so $ad, c_3c \liesin Q$.

\ind Now $ad \liesin P_3$;

\ind and since $c \out P_3$ and $c \in Q$ we have $P_3 \apart Q$;

\ind so $P_3 \meets_{ad} Q$.

\ind Also $c_3c \liesin Q_3$;

\ind and since $a \out Q_3$ and $a \in Q$ we have $Q_3 \apart Q$,

\ind so $Q_3 \meets_{c_3c} Q$.

\ind Then since $P_3 \parallel Q_3$ theorem~2.36(vi) gives
$ad \parallel c_3c$.

\ind Together with $ac_3 = l_3 \parallel m = dc$, this establishes that
$\vec a{c_3} \congA \vec dc$,

\ind so $\vec a{c_3} = \vec dc$.

\ind Then $\vec ac \equiv \vec a{c_1} + \vec{c_1}d + \vec dc =
\vec a{c_1} + \vec a{c_2} + \vec a{c_3}$.

This shows that, for any coordinate frame $(a,b_1,b_2,b_3)$, \newline
$\forall^\text{cp} a,b_1,b_2,b_3\ \forall c\out P_1,P_2,P_3\ \forall c_1\from
l_1\ \forall c_2\from l_2\ \forall c_3\from l_3\ (\pi(c) = (c_1,c_2,c_3) \imp a
\apart c_1,c_2,c_3 \and \vec ac = \vec a{c_1} + \vec a{c_2} + \vec
a{c_3})$.~$(*)$

\smallbreak

Now we prove the general case.

Consider any coordinate frame $(a,b_1,b_2,b_3)$, with coordinate axes
$l_1,l_2,l_3$ and coordinate planes $P_1,P_2,P_3$, and any point $c$, with
projections $c_1,c_2,c_3$.

\ind By theorem~3.60 choose the planes $Q_1,Q_2,Q_3$ such that $c \in
Q_1,Q_2,Q_3$ and $P_1 \preparallel Q_1$ and $P_2 \preparallel Q_1$ and $P_3
\preparallel Q_3$ and $Q_1 \meets_{c_1} l_1$ and $Q_2 \meets_{c_2} l_2$ and $Q_3
\meets_{c_3} l_3$.

\ind By theorem~2.10(i) choose a point $d\out P_3, P_1, P_2, Q_1,
Q_2, Q_3$.

\ind By theorem~3.8(i) choose the lines $m_1,m_2,m_3$ such that $d \in
m_1,m_2,m_3$ and $l_1 \preparallel m_1$ and $l_2 \preparallel m_2$ and $l_3
\preparallel m_3$.

\ind Choose a point $e_1\from m_1$, a point $e_2 \from m_2$, and a point $e_3
\from m_3$, such that $d \apart e_1,e_2,e_3$.

\ind Thus $l_1 \preparallel m_1 = de_1$ and $l_2 \preparallel m_2 = de_2$ and
$l_3 \preparallel m_3 = de_3$,

\ind so by theorem~3.8(vi) $d,e_1,e_2,e_3$ are contraplanar,

\ind so $m_1 \meets_d m_2$ and $m_2 \meets_d m_3$ and $m_3 \meets_d m_1$,

\ind so by theorem~3.8(iv) $P_3 \preparallel de_1e_2$ and $P_1
\preparallel de_2e_3$ and $P_2 \preparallel de_3e_1$,

\ind so by theorem~3.5(iii) $Q_3 \preparallel de_1e_2$ and
$Q_1 \preparallel de_2e_3$ and $Q_2 \preparallel de_3e_1$,

\ind but since $d \out Q_1,Q_2,Q_3$ we have $Q_3 \apart de_1e_2$ and $Q_1
\apart de_2e_3$ and $Q_2 \apart de_3e_1$,

\ind so by theorem~3.5(iv) $Q_3 \parallel de_1e_2$ and $Q_1 \parallel
de_2e_3$ and $Q_2 \parallel de_3e_1$,

\ind so $c \out de_1e_2, de_2e_3, de_3e_1$.

\ind By theorem~3.60 choose the planes $R_1,R_2,R_3$ such that $d \in
R_1,R_2,R_3$ and $P_1 \preparallel R_1$ and $P_2 \preparallel R_2$ and $P_3
\preparallel R_3$ and $R_1 \meets l_1$ and $R_2 \meets l_2$ and $R_3 \meets
l_3$.

\ind Choose the points $d_1,d_2,d_3$ such that $R_1 \meets_{d_1} l_1$ and $R_2
\meets_{d_2} l_2$ and $R_3 \meets_{d_3} l_3$. These points are the projections
$d_1 \equiv \pi_1(d)$ and $d_2 \equiv \pi_2(d)$ and $d_3 \equiv \pi_3(d)$ of $d$
relative to the coordinate frame $(a,b_1,b_2,b_3)$.

\ind Since $d \out P_1, P_2, P_3$, applying ($*$) gives $a \apart
d_1,d_2,d_3$ and $\vec ad = \vec a{d_1} + \vec a{d_2} + \vec a{d_3}$.

\ind By theorem~3.60, applied to the coordinate frame $(d,e_1,e_2,e_3)$, choose
the planes $Q_1',Q_2',Q_3'$ such that $c \in Q_1',Q_2',Q_3'$ and $de_2e_3
\preparallel Q_1'$ and $de_3e_1 \preparallel Q_2'$ and $de_1e_2 \preparallel
Q_3'$ and $Q_1' \meets de_1$ and $Q_2' \meets de_2$ and $Q_3' \meets de_3$.

\ind Choose the points $c_1^*,c_2^*,c_3^*$ such that $Q_1' \meets_{c_1^*} de_1$
and $Q_2' \meets_{c_2^*} de_2$ and $Q_3' \meets_{c_3^*} de_3$. These points are
the projections of $c$ relative to the coordinate frame $(d,e_1,e_2,e_3)$.

\ind Then $Q_1 \preparallel P_1 \preparallel de_2e_3 \preparallel Q_1'$
and $c \in Q_1,Q_1'$,

\ind so by theorem~3.8(ii) $Q_1 = Q_1'$.

\ind Similarly $Q_2 = Q_2'$ and $Q_3 = Q_3'$.

\ind Since $c \out de_1e_2, de_2e_3, de_3e_1$, applying ($*$) to the coordinate
frame $(d,e_1,e_2,e_3)$ gives $d \apart c_1^*, c_2^*, c_3^*$ and $\vec dc = \vec
d{c_1^*} + \vec d{c_3^*} + \vec d{c_3^*}$.

\ind Since $Q_1 \meets_{c_1} l_1$ we have $l_1 \liesout Q_1$,

\ind and also $c_1 \in l_1,Q_1$ and $c_1^* \in de_1,Q_1$ and $d_1 \in
l_1,R_1$ and $d \in de_1,R_1$,

\ind so by theorem~3.25(xviii) $\vec{c_1}{c_1^*} = \vec{d_1}d$,

\ind so by theorem~3.27(viii) $\vec{c_1}{d_1} = \vec{c_1^*}d$,

\ind so by theorem~3.25(ii) $\vec{d_1}{c_1} = \vec d{c_1^*}$.

\ind Similarly $\vec{d_2}{c_2} = \vec d{c_2^*}$ and $\vec{d_3}{c_3} =
\vec d{c_3^*}$.

\ind Then $\vec ac \equiv \vec ad + \vec dc = \vec a{d_1} + \vec a{d_2} + \vec
a{d_3} + \vec d{c_1^*} + \vec d{c_2^*} + \vec d{c_3^*} = \vec a{d_1} + \vec
a{d_2} + \vec a{d_3} + \vec{d_1}{c_1} + \vec{d_2}{c_2} + \vec{d_3}{c_3} = \vec
a{c_1} + \vec a{c_2} + \vec a{c_3}$.

This shows that, for any coordinate frame $(a,b_1,b_2,b_3)$, \newline
$\forall^\text{cp} a,b_1,b_2,b_3\ \forall c\ \forall c_1\from l_1\ \forall
c_2\from l_2\ \forall c_3\from l_3\ (\pi(c) = (c_1,c_2,c_3) \imp \vec ac = \vec
a{c_1} + \vec a{c_2} + \vec a{c_3})$.

\smallbreak

Conversely consider any coordinate frame $(a,b_1,b_2,b_3)$, with coordinate axes
$l_1,l_2,l_3$ and coordinate planes $P_1,P_2,P_3$, and any points $c$ and
$c_1\from l_1$ and $c_2\from l_2$ and $c_3\from l_3$ such that $\vec ac = \vec
a{c_1} + \vec a{c_2} + \vec a{c_3}$.

\ind By theorem~3.60 choose the planes $Q_1,Q_2,Q_3$ such that $P_1
\preparallel Q_1$ and $P_2 \preparallel Q_2$ and $P_3 \preparallel Q_3$ and $c
\in Q_1,Q_2,Q_3$ and $Q_1 \meets l_1$ and $Q_2 \meets l_2$ and $Q_3 \meets l_3$.

\ind Choose the points $c_1',c_2',c_3'$ such that $Q_1 \meets_{c_1'} l_1$ and
$Q_2 \meets_{c_2'} l_2$ and $Q_3 \meets_{c_3'} l_3$.

\ind Thus $\pi(c) = (c_1',c_2',c_3')$.

\ind By what has just been proved, $\vec ac = \vec a{c_1'} + \vec a{c_2'} +
\vec a{c_3'}$.

\ind Choose the point $d$ such that $\vec ad = \vec{c_1'}{c_1} =
\vec{c_2}{c_2'} + \vec{c_3}{c_3'}$.

\ind Now $a,c_1,c_1' \in l_1$, so by theorem~3.25(xiii) $d \in l_1$.

\ind Also $a,c_2,c_2' \in l_2 \liesin P_1$ and $c_3,c_3' \in l_3 \liesin P_1$,
so by theorem~3.27(x) $d \in P_1$.

\ind But by theorem~3.59(i) $P_1 \meets_a l_1$, so $d = a$,

\ind so by theorem~3.25(iii) $c_1 = c_1'$.

\ind Similarly $c_2 = c_2'$ and $c_3 = c_3'$.

\ind Thus $\pi(c) = (c_1,c_2,c_3)$.

This shows that, for any coordinate frame $(a,b_1,b_2,b_3)$, \newline
$\forall^\text{cp} a,b_1,b_2,b_3\ \forall c\ \forall c_1\from l_1\ \forall
c_2\from l_2\ \forall c_3\from l_3\ ( \vec ac = \vec a{c_1} + \vec a{c_2} + \vec
a{c_3} \imp \pi(c) = (c_1,c_2,c_3))$.

This proves part~(i).

\medbreak

For the rest of the proof, consider any coordinate frame $(a,b_1,b_2,b_3)$, with
coordinate axes $l_1,l_2,l_3$ and coordinate planes $P_1,P_2,P_3$.

\ind (ii)

\ind Consider any points $c_1,d_1\from l_1$ and $c_2,d_2 \from l_2$ and
$c_3,d_3\from l_3$.

\iind Suppose $\vec a{c_1} + \vec a{c_2} + \vec a{c_3} \apart \vec a{d_1} + \vec
a{d_2} + \vec a{d_3}$.

\iiind Then by theorem~3.27(vii) $\vec a{c_1} \apart \vec a{d_1} \OR
\vec a{c_2} \apart \vec a{d_2} \OR \vec a{c_3} \apart \vec a{d_3}$,

\iiind so by theorem~3.26(iii) $c_1 \apart d_1 \OR c_2 \apart d_2 \OR c_3
\apart d_3$.

\iind This shows that $\vec a{c_1} + \vec a{c_2} + \vec a{c_3} \apart \vec
a{d_1} + \vec a{d_2} + \vec a{d_3} \imp c_1 \apart d_1 \OR c_2 \apart d_2 \OR
c_3 \apart d_3$.

\iind Conversely suppose $c_1 \apart d_1$.

\iiind By theorem~3.25(i) choose the point $f$ such that $\vec{d_1}{c_1} =
\vec af$, and choose the point $f'$ such that $\vec{c_2}{d_2} +
\vec{c_3}{d_3} = \vec a{f'}$.

\iiind By theorem~3.25(xiii) $f \in l_1$.

\iiind On the other hand $a,c_2,d_2 \in l_2 \liesin P_1$ and $c_3,d_3 \in
l_3 \liesin P_1$,

\iiind so by theorem~3.27(x) $f' \in P_1$.

\iiind By theorem~3.59(i) $P_1 \meets_a l_1$,

\iiind and by theorem~3.25(iii) $a \apart f$,

\iiind so $f \out P_1$,

\iiind so $f \apart f'$,

\iiind so by theorem~3.26(iii) $\vec{d_1}{c_1} = \vec af \apart \vec a{f'} =
\vec{c_2}{d_2} + \vec{c_3}{d_3}$,

\iiind so $\0 \apart \vec{c_1}{d_1} + \vec{c_2}{d_2} + \vec{c_3}{d_3}$,

\iiind so $\vec a{c_1} + \vec a{c_2} + \vec a{c_3} \apart \vec a{c_1} + \vec
a{c_2} + \vec a{c_3} + \vec{c_1}{d_1} + \vec{c_2}{d_2} + \vec{c_3}{d_3} = \vec
a{d_1} + \vec a{d_2} + \vec a{d_3}$.

\iind This shows that $c_1 \apart d_1 \imp \vec a{c_1} + \vec a{c_2} + \vec
a{c_3} \apart \vec a{d_1} + \vec a{d_2} + \vec a{d_3}$.

\iind Similarly $c_2 \apart d_2 \imp \vec a{c_1} + \vec a{c_2} + \vec
a{c_3} \apart \vec a{d_1} + \vec a{d_2} + \vec a{d_3}$

\iind and $c_3 \apart d_3 \imp \vec a{c_1} + \vec a{c_2} + \vec
a{c_3} \apart \vec a{d_1} + \vec a{d_2} + \vec a{d_3}$.

\iind Thus $\vec a{c_1} + \vec a{c_2} + \vec a{c_3} \apart \vec a{d_1} + \vec
a{d_2} + \vec a{d_3} \iff c_1 \apart d_1 \OR c_2 \apart d_2 \OR c_3 \apart d_3$.

\ind This shows that $\forall c_1,d_1\from l_1\ \forall c_2,d_2 \from l_2\
\forall c_3,d_3\from l_3\ (\vec a{c_1} + \vec a{c_2} + \vec a{c_3} \apart \vec
a{d_1} + \vec a{d_2} + \vec a{d_3} \iff c_1 \apart d_1 \OR c_2 \apart d_2 \OR
c_3 \apart d_3)$.

\medbreak

\ind (iii)

\ind For any points $c,d$, with projections $c_1,c_2,c_3$ and $d_1,d_2,d_3$,
$$\eqqalign\quad{
c \apart d
&\iff \vec ac \apart \vec ad &\text{by theorem~3.26(iii)} \cr
&\iff \vec a{c_1} + \vec a{c_2} + \vec a{c_3} \apart \vec a{d_1} + \vec a{d_2}
+ \vec a{d_3} &\text{by part~(i)} \cr
&\iff c_1 \apart d_1 \OR c_2 \apart d_2 \OR c_3 \apart d_3
&\text{by part~(ii).} \cr
&\iff (c_1,c_2,c_3) \apart (d_1,d_2,d_3). &\cr
}$$

\ind Thus $\pi$ respects apartness and is two-to-two.

\ind Consider any triple of points $(c_1,c_2,c_3): points(l_1) \times
points(l_2) \times points(l_3)$.

\iind By theorem~3.25(i) choose the point $c$ such that $\vec a{c_1} + \vec
a{c_2} + \vec a{c_3} = \vec ac$.

\iind By part~(i) $\pi(c) = (c_1,c_2,c_3)$,

\iind so $\exists c\ \pi(c) = (c_1,c_2,c_3)$.

\ind This shows that $\pi$ is surjective.

\ind Thus $\pi:\P\to points(l_1) \times points(l_2) \times points(l_3)$ is a
positive bijection.

\medbreak

\ind (iv)

\ind Now $P_1 \preparallel P_1$ and $a \in P_1$ and by theorem~3.59(i) $P_1
\meets_a l_1$,

\ind so $\pi_1(a) = a$.

\ind Similarly $\pi_2(a), \pi_3(a) = a$,

\ind so $\pi(a) = (a,a,a)$.

\ind By theorem~3.60 choose the plane $Q_1$ such that $P_1 \preparallel Q_1$
and $b_1 \in Q_1$ and $Q_1 \meets l_1$.

\ind But $b_1 \in Q_1,l_1$, so $Q_1 \meets_{b_1} l_1$, so $b_1 = \pi_1(b_1)$.

\ind Also $P_2 \preparallel P_2$ and $b_1 \in P_2$ and by
theorem~3.59(i) $P_2 \meets_a l_2$,

\ind so $\pi_2(b_1) = a$.

\ind Similarly $\pi_3(b_1) = a$.

\ind Thus $\pi(b_1) = (b_1,a,a)$.

\ind Similarly $\pi(b_2) = (a,b_2,a)$ and $\pi(b_3) = (a,a,b_3)$.

\medbreak

\ind (v)

\ind Consider any $i:\set{1,2,3}$, any line $l$, and any points $c,d\from l$.

\iind By theorem~3.60 choose the planes $Q,R$ such that $P_i \preparallel
Q,R$ and $c \in Q$ and $d \in R$ and $Q \meets_{\pi_i(c)} l_i$ and $R
\meets_{\pi_i(d)} l_i$.

\iind Theorem~3.9(i) gives $P_i \meets l \and c \apart d \imp \pi_i(c)
\apart \pi_i(d)$.

\iind Since $P_i \meets l_i$ theorem~3.9(i) also gives $\pi_i(c) \apart
\pi_i(d) \imp P_i \meets l \and c \apart d$.

\ind This shows that $\forall i:\set{1,2,3}\ \forall l\ \forall c,d\from l\
(P_i \meets l \and c \apart d \iff \pi_i(c) \apart \pi_i(d))$.

\medbreak

\ind (vi)

\ind Consider any $i:\set{1,2,3}$, any line $l$, and any points $c,d,e\from l$.

\iind By theorem~3.60(i) choose the planes $Q,R,S$ such that $P_i \preparallel
Q,R,S$ and $c \in Q$ and $d \in R$ and $e \in S$ and $Q \meets_{\pi_i(c)} l_i$
and $R \meets_{\pi_i(d)} l_i$ and $S \meets_{\pi_i(e)} l_i$.

\iind Suppose $P_i \meets l$ and $\B(c,d,e)$.

\iiind Since $R \preparallel P_i \meets l$ theorem~3.5(vi) gives $R \meets
l$,

\iiind so $l \liesout R$,

\iiind so by theorem~3.9(ii) $\B(\pi_i(c),\pi_i(d),\pi_i(e))$.

\iind This shows that $P_i \meets l \and \B(c,d,e) \imp
\B(\pi_i(c),\pi_i(d),\pi_i(e))$.

\iind Conversely suppose $\B(\pi_i(c),\pi_i(d),\pi_i(e))$.

\iiind Since $\pi_i(c) \apart \pi_i(d)$ theorem~3.62 gives $c \out R$,

\iiind so $l \liesout R$,

\iiind so $R \meets_d l$.

\iiind Since $P_i \preparallel R \meets l$ theorem~3.5(vi) gives $P_i
\meets l$.

\iiind Since $R \meets_{\pi_i(d)} l_i$ we have $l_i \liesout R$,

\iiind so by theorem~3.9(ii) $\B(c,d,e)$.

\iind This shows that $\B(\pi_i(c),\pi_i(d),\pi_i(e)) \imp P_i \meets l
\and \B(c,d,e)$.

\ind This shows that $\forall i:\set{1,2,3}\ \forall l\ \forall c,d,e\from l\
(P_i \meets l \and \B(c,d,e) \iff \B(\pi_i(c),\pi_i(d),\pi_i(e)))$.

This completes the proof of the theorem. \qed }

\theorem 3.65. For any coordinate frame $(a,b_1,b_2,b_3)$, with coordinate
axes $l_1,l_2,l_3$,

\item{} $\forall c,d,e\ \forall c_1,d_1,e_1\from l_1\ \forall c_2,d_2,e_2\from
l_2\ \forall c_3,d_3,e_3\from l_3\ (\pi(c)=(c_1,c_2,c_3) \and
\pi(d)=(d_1,d_2,d_3) \and \pi(e)=(e_1,e_2,e_3) \imp (\vec ac + \vec ad = \vec ae
\iff \vec a{c_1} + \vec a{d_1} = \vec a{e_1} \and \vec a{c_2} + \vec a{d_2} =
\vec a{e_2} \and \vec a{c_3} + \vec a{d_3} = \vec a{e_3}))$.

\indentedlayout{

\proof

Consider any coordinate frame $(a,b_1,b_2,b_3)$, with coordinate axes
$l_1,l_2,l_3$.

\ind Consider any points $c,d,e$, with projections $c_1,c_2,c_3$ and
$d_1,d_2,d_3$ and $e_1,e_2,e_3$, respectively.

\iind Suppose $\vec ac + \vec ad = \vec ae$.

\iiind Choose the vectors $e'_1,e'_2,e'_3$ such that $\vec a{c_1}+\vec a{d_1} =
\vec a{e'_1}$ and $\vec a{c_2}+\vec a{d_2} = \vec a{e'_2}$ and $\vec
a{c_3}+\vec a{d_3} = \vec a{e'_3}$.

\iiind By theorem~3.27(ix) $e'_1 \in l_1$ and $e'_2 \in l_2$ and $e'_3 \in
l_3$.

\iiind By theorem~3.64(i) $\vec a{e'_1} + \vec a{e'_2} + \vec a{e'_3} =
(\vec a{c_1}+\vec a{d_1}) + (\vec a{c_2}+\vec a{d_2}) + (\vec a{c_3}+\vec
a{d_3}) = \vec ac + \vec ad = \vec ae = \vec a{e_1} + \vec a{e_2} + \vec
a{e_3}$,

\iiind so by theorem~3.64(ii) $e'_1 = e_1$ and $e'_2 = e_2$ and $e'_3 = e_3$,

\iiind so $\vec a{c_1}+\vec a{d_1} = \vec a{e_1}$ and $\vec a{c_2}+\vec a{d_2} =
\vec a{e_2}$ and $\vec a{c_3}+\vec a{d_3} = \vec a{e_3}$.

\iind This shows that $\vec ac + \vec ad = \vec ae \imp
\vec a{c_1} + \vec a{d_1} = \vec a{e_1} \and
\vec a{c_2} + \vec a{d_2} = \vec a{e_2} \and
\vec a{c_3} + \vec a{d_3} = \vec a{e_3}$.

\iind Conversely suppose $\vec a{c_1} + \vec a{d_1} = \vec a{e_1}$ and
$\vec a{c_2} + \vec a{d_2} = \vec a{e_2}$ and $\vec a{c_3} + \vec a{d_3} = \vec
a{e_3}$.

\iiind Then by theorem~3.64(i) $\vec ac + \vec ad = \vec a{c_1} + \vec a{c_2} +
\vec a{c_3} + \vec a{d_1} + \vec a{d_2} + \vec a{d_3} =
\vec a{e_1} + \vec a{e_2} + \vec a{e_3} = \vec ae$.

\iind This shows that $\vec a{c_1} + \vec a{d_1} = \vec a{e_1} \and
\vec a{c_2} + \vec a{d_2} = \vec a{e_2} \and
\vec a{c_3} + \vec a{d_3} = \vec a{e_3} \imp \vec ac + \vec ad = \vec ae$.

\ind This shows that $\forall c,d,e\ \forall c_1,d_1,e_1\from l_1\ \forall
c_2,d_2,e_2\from l_2\ \forall c_3,d_3,e_3\from l_3\ (\pi(c)=(c_1,c_2,c_3) \and
\pi(d)=(d_1,d_2,d_3) \and \pi(e)=(e_1,e_2,e_3) \imp (\vec ac + \vec ad = \vec ae
\iff \vec a{c_1} + \vec a{d_1} = \vec a{e_1} \and \vec a{c_2} + \vec a{d_2} =
\vec a{e_2} \and \vec a{c_3} + \vec a{d_3} = \vec a{e_3}))$.

This proves the theorem, for any coordinate frame. \qed }

\defn Given any coordinate frame $(a,b_1,b_2,b_3)$, whose axes have coordinate
functions $f_1,f_2,f_3$, and with projection functions $\pi_1,\pi_2,\pi_3$,
define the \i{coordinate function} $f:\P \to DVR^3$ for the frame by
$$ \forall c\ f(c) \equiv (f_1(\pi_1(c)), f_2(\pi_2(c)), f_3(\pi_3(c))). $$

\theorem 3.66. For any coordinate frame $(a,b_1,b_2,b_3)$, with coordinate
function $f$,

\item{(i)} $f:\P \to DVR^3$ is a positive bijection,

\item{(ii)} $f(a) = (0,0,0)$ and $f(b_1) = (1,0,0)$ and $f(b_2) = (0,1,0)$
and $f(b_3) = (0,0,1)$,

\item{(iii)} $\forall c,d,e\ (\vec ac + \vec ad = \vec ae \iff f(c) + f(d) =
f(e))$,

\item{(iv)} $\forall c,c',d,d',e,e'\ (\vec c{c'} + \vec d{d'} = \vec e{e'}
\iff f(c')-f(c)+f(d')-f(d) = f(e')-f(e))$.

\indentedlayout{

\proof

Consider any coordinate frame $(a,b_1,b_2,b_3)$, whose coordinate axes
$l_1,l_2,l_3$ have coordinate functions $f_1,f_2,f_3$ and with projection
functions $\pi_1,\pi_2,\pi_3$, and with coordinate function $f$.

\ind (i)

\ind For any points $c,d$, with projections $c_1,c_2,c_3$ and $d_1,d_2,d_3$,
respectively,
$$\eqqalign\ {
c \apart d
&\iff \vec ac \apart \vec ad &\text{by theorem~3.26(iii)} \cr
&\iff \vec a{c_1}+\vec a{c_2}+\vec a{c_3} \apart
\vec a{d_1}+\vec a{d_2}+\vec a{d_3}
&\text{by theorem~3.64(i)} \cr
&\iff c_1 \apart d_1 \OR c_2 \apart d_2 \OR c_3 \apart d_3
&\text{by theorem~3.64(ii)} \cr
&\iff f_1(c_1) \apart f_1(d_1) \OR f_2(c_2) \apart f_2(d_2) \OR
f_3(c_3) \apart f_3(d_3)
&\text{by theorem~3.53(ii)} \cr
&\iff f(c) \apart f(d). &\cr
}$$

\ind Thus $f$ respects apartness and is two-to-two.

\ind Consider any $(x_1,x_2,x_3):DVR^3$.

\iind Choose the points $c_1 = f_1\inv(x_1) \in l_1$ and $c_2 = f_2\inv(x_2)
\in l_2$ and $c_3 = f_3\inv(x_3) \in l_3$.

\iind Choose the point $c$ such that $\vec ac = \vec a{c_1} + \vec a{c_2} +
\vec a{c_3}$.

\iind Then by theorem~3.64(i) $\pi(c) = (c_1,c_2,c_3)$,

\iind so $f(c) = (f_1(\pi_1(c)), f_2(\pi_2(c)), f_3(\pi_3(c))) =
(f_1(c_1), f_2(c_2), f_3(c_3)) = (x_1,x_2,x_3)$.

\iind Thus $\exists c\ f(c) = (x_1,x_2,x_3)$.

\ind This shows that $f$ is surjective.

\ind Thus $f$ is a positive bijection.

\medbreak

\ind (ii)

\ind By theorem~3.64(iv) and theorem~3.53(iii), $f(a) = (f_1(a),f_2(a),f_3(a))
= (0,0,0)$,

\ind and $f(b_1) = (f_1(b_1),f_2(a),f_3(a)) = (1,0,0)$,

\ind and $f(b_2) = (f_1(a),f_2(b_2),f_3(a)) = (0,1,0)$,

\ind and $f(b_3) = (f_1(a),f_2(a),f_3(b_3)) = (0,0,1)$.

\medbreak

\ind (iii)

\ind For any points $c,d,e$, with projections $c_1,c_2,c_3$ and
$d_1,d_2,d_3$ and $e_1,e_2,e_3$, respectively,
$$\eqqalign{\hskip-24pt}{
\vec ac + \vec ad = \vec ae
&\iff \vec a{c_1} + \vec a{d_1} = \vec a{e_1} \and
\vec a{c_2} + \vec a{d_2} = \vec a{e_2}
&\cr&\phantom{{}\iff{}}
\and \vec a{c_3} + \vec a{d_3} = \vec a{e_3}
&\text{by theorem~3.65} \cr
&\iff f_1(c_1) + f_1(d_1) = f_1(e_1) \and
f_2(c_2) + f_2(d_2) = f_2(e_2)
&\cr&\phantom{{}\iff{}}
\and f_3(c_3) + f_3(d_3) = f_3(e_3)
&\text{by theorem~3.54(ii)} \cr
&\iff f(c) + f(d) = f(e). &\cr
}$$

\medbreak

\ind (iv)

\ind Consider any points $c,c',d,d',e,e'$.

\iind Choose the points $c^*,d^*,e^*$ such that $\vec a{c'} + \vec a{d'} = \vec
a{c^*}$ and $\vec ac + \vec ad = \vec a{d^*}$ and $\vec a{c^*} + \vec ae = \vec
a{e^*}$.

\iind By part~(iii) $f(c')+f(d') = f(c^*)$ and $f(c)+f(d)=f(d^*)$ and
$f(c^*)+f(e) = f(e^*)$.

\iind Then
$$\eqqalign\quad{
\vec c{c'} + \vec d{d'} = \vec e{e'}
&\iff \vec a{c'} - \vec ac + \vec a{d'} - \vec ad = \vec a{e'} - \vec ae &\cr
&\iff \vec a{c'} + \vec a{d'} + \vec ae = \vec ac + \vec ad + \vec a{e'} &\cr
&\iff \vec a{e^*} = \vec a{d^*} + \vec a{e'} &\cr
&\iff f(e^*) = f(d^*) + f(e') &\text{by part~(iii)} \cr
&\iff f(c')+f(d')+f(e) = f(c)+f(d)+f(e') &\cr
&\iff f(c')-f(c)+f(d')-f(d) = f(e')-f(e). &\cr
}$$

\ind This shows that $\forall c,c',d,d',e,e'\ (\vec c{c'} + \vec d{d'} = \vec
e{e'} \iff f(c')-f(c)+f(d')-f(d) = f(e')-f(e))$.

This proves the theorem, for any coordinate frame. \qed }

\theorem 3.67. For any coordinate frame $(a,b_1,b_2,b_3)$, with coordinate
function $f:\P \to DVR^3$, and any separate points $a^*,b^*$, giving a
coordinate function $f^*$ on the line $l\equiv a^*b^*$, if we define $u \equiv
f(a^*)$ and $v \equiv f(b^*)-f(a^*)$, then

\item{(i)} $\forall c\ \forall x:DVR\ (c \in l \and f^*(c) = x \iff
f(c) = u+xv)$,

\item{(ii)} $\forall c\ (c \in l \iff \exists x:DVR\ f(c) = u+xv)$,

\item{(iii)} $\forall c\ (c \out l \iff f(c)-u \propapart v)$.

\medskip\f
(For part~(iii) recall the proportionality relations $\propapart,\propto$ for
tuples, defined in \S0.21.)

\indentedlayout{

\proof

Consider any coordinate frame $(a,b_1,b_2,b_3)$, with coordinate axes
$l_1,l_2,l_3$, coordinate planes $P_1,P_2,P_3$, and coordinate function $f:\P
\to DVR^3$, and any separate points $a^*,b^*$.

\ind Define the coordinate function $f^*$ on the line $l\equiv a^*b^*$,
and $u \equiv f(a^*)$ and $v \equiv f(b^*)-f(a^*)$.

\ind (i)

\ind Consider any point $c$ and any $x:DVR$, such that $c \in l$ and
$f^*(c) = x$.

\iind By theorem~3.60(i) choose the planes $Q_1,R_1,S_1$ such that $P_1
\preparallel Q_1,R_1,S_1$ and $a^* \in Q_1$ and $b^* \in R_1$ and $c \in S_1$
and $Q_1,R_1,S_1 \meets l_1$.

\iind Choose the points $a^*_1,b^*_1,c_1$ such that $Q_1 \meets_{a^*_1} l_1$
and $R_1 \meets_{b^*_1} l_1$ and $S_1 \meets_{c_1} l_1$. (Thus $a^*_1 \equiv
\pi_1(a^*)$ and $b^*_1 \equiv \pi_1(b^*)$ and $c_1 \equiv \pi_1(c)$.)

\iind Suppose $v_1 \apart 0$.

\iiind Then $f_1(a^*_1) \apart f_1(b^*_1)$,

\iiind so $a^*_1 \apart b^*_1$,

\iiind so by theorem~3.62 $Q_1 \apart R_1$,

\iiind so by theorem~3.5(iv) $Q_1 \parallel R_1$,

\iiind so $b^* \out Q_1$ and $a^* \out R_1$,

\iiind so $l = a^*b^* \liesout Q_1,R_1$,

\iiind so $Q_1 \meets_{a^*} l$ and $R_1 \meets_{b^*} l$.

\iiind Since $S_1 \preparallel Q_1 \meets l$ theorem~3.5(vi) gives $S_1 \meets
l$,

\iiind so $S_1 \meets_c l$.

\iiind Suppose $a^* \apart c$.

\iiiind Then by theorem~3.37(vi)
$\propB{\vec{a^*}c}{\vec{a^*}{b^*}}{\vec{a^*_1}{c_1}}{\vec{a^*_1}{b^*_1}}$,

\iiiind so by theorem~3.35(ii) $\vec{a^*_1}{c_1} \apart \0$,
so $a^*_1 \apart c_1$,

\iiiind so by theorem~3.55 $(f^*(c)-f^*(a^*))(f^*(b^*)-f^*(a^*))\inv
= (f_1(c_1)-f_1(a^*_1))(f_1(b^*_1)-f_1(a^*_1))\inv$,

\iiiind but by theorem~3.53(iii) $f^*(a^*) = 0$ and $f^*(b^*)-f^*(a^*) = 1$,

\iiiind so $f_1(c_1) = f_1(a^*_1) + f^*(c)(f_1(b^*_1)-f_1(a^*_1)) = u_1 +
xv_1$.

\iiind This shows that $a^* \apart c \imp f_1(c_1) = u_1 + xv_1$.

\iiind Suppose $a^* = c$.

\iiiind Then $x = f^*(c) = f^*(a^*) = 0$,

\iiiind so $f_1(c_1) = f_1(a^*_1) = u_1 = u_1 + xv_1$.

\iiind This shows that $a^* = c \imp f_1(c_1) = u_1 + xv_1$.

\iiind Hence by theorem~0.1 $f_1(c_1) = u_1 + xv_1$.

\iind This shows that $v_1 \apart 0 \imp f_1(c_1) = u_1 + xv_1$.

\iind Suppose $v_1 = 0$.

\iiind Then $f_1(a^*_1) = f_1(b^*_1)$,

\iiind so $a^*_1 = b^*_1$,

\iiind so by theorem~3.62 $Q_1 = R_1$,

\iiind so $a^*,b^* \in Q_1$,

\iiind so $l \equiv a^*b^* \liesin Q_1$,

\iiind so $c \in Q_1$,

\iiind so by theorem~3.62 $c_1 = a^*_1$,

\iiind so $f_1(c_1) = f_1(a^*_1) = u_1 = u_1 + xv_1$.

\iind This shows that $v_1 = 0 \imp f_1(c_1) = u_1 + xv_1$.

\iind Hence by theorem~0.1 $f_1(c_1) = u_1 + xv_1$.

\iind Similarly $f_2(c_2) = u_2 + xv_2$ and $f_3(c_3) = u_3 + xv_3$.

\iind Thus $f(c) = (u_1 + xv_1, u_2 + xv_2, u_3 + xv_3) = u + xv$.

\ind This shows that $\forall c\ \forall x:DVR\ (c \in l \and f^*(c) = x \imp
f(c) = u+xv)$.

\ind Conversely consider any point $c$ and any $x:DVR$ such that $f(c) =
u+xv$.

\iind Choose the point $c' = {f^*}\inv(x) \in l$.

\iind Then $f^*(c') = x$,

\iind so by what has just been proved $f(c') = u+xv = f(c)$,

\iind so $c' = c$,

\iind so $c \in l$ and $f^*(c) = x$.

\ind This shows that $\forall c\ \forall x:DVR\ (f(c) = u+xv \imp c \in l
\and f^*(c) = l)$.

\ind Thus $\forall c\ \forall x:DVR\ (c \in l \and f^*(c) = x \iff f(c) =
u+xv)$.

\medbreak

\ind (ii) follows immediately from (i).

\medbreak

\ind (iii)

\ind Consider any point $c$.

\iind Since $a^* \apart b^*$ we have $f(a^*) \apart f(b^*)$, so $v \apart \0$,

\iind so choose $j$ such that $v_j \apart 0$.

\iind By theorem~3.60 choose the planes $Q_j,R_j,S_j$ such that $P_j
\preparallel Q_j,R_j,S_j$ and $a^* \in Q_j$ and $b^* \in R_j$ and $c \in S_j$
and $Q_j,R_j,S_j \meets l_j$.

\iind Choose the points $a^*_j,b^*_j,c_j$ such that $Q_j \meets_{a^*_j} l_j$
and $R_j \meets_{b^*_j} l_j$ and $S_j \meets_{c_j} l_j$. (Thus $a^*_j \equiv
\pi_j(a^*)$ and $b^*_j \equiv \pi_j(b^*)$ and $c_j \equiv \pi_j(c)$.)

\iind Now $f_j(b^*_j)-f_j(a^*_j) \equiv v_j \apart 0$,

\iind so $b^*_j \apart a^*_j$,

\iind so by theorem~3.62 $b^* \out Q_j$,

\iind so $l \liesout Q_j$,

\iind so $Q_j \meets_{a^*} l$.

\iind Since $S_j \preparallel P_j \preparallel Q_j \meets l$,
theorem~3.5(iii,vi) give $S_j \meets l$,

\iind so choose the point $d$ such that $S_j \meets_d l$.

\iind By condition~(b) choose $x:DVR$ such that $f(d) = u+xv$.

\iind By theorem~3.62 $c_j = \pi_j(d)$,

\iind so $f_j(c_j) = f_j(\pi_j(d)) = u_j + xv_j$,

\iind so $x = (f_j(c_j)-u_j)v_j\inv$.

\iind Suppose $c \out l$.

\iiind Since $d \in l$ we have $c \apart d$, so $f(c) \apart
f(d)$,

\iiind so choose $i$ such that $f_i(\pi_i(c)) \apart f_i(\pi_i(d))$.

\iiind Thus $f_i(\pi_i(c)) \apart f_i(\pi_i(d)) = u_i + xv_i$,

\iiind so $f_i(\pi_i(c))-u_i \apart xv_i = (f_j(c_j)-u_j)v_j\inv v_i$,

\iiind so $f(c)-u \propapart v$.

\iind This shows that $c \out l \imp f(c)-u \propapart v$.

\iind Conversely suppose $f(c)-u \propapart v$.

\iiind Since $v_j \apart 0$ choose $i$ such that $(f_j(c_j) - u_j) v_j\inv v_i
\apart f_i(\pi_i(c)) - u_i$.

\iiind Thus $xv_i \apart f_i(\pi_i(c)) - u_i$,

\iiind so $f_i(\pi_i(c)) \apart u_i + xv_i = f_i(\pi_i(d))$,

\iiind so $\pi_i(c) \apart \pi_i(d)$, so $\pi(c) \apart \pi(d)$,

\iiind so by theorem~3.64(iii) $c \apart d$,

\iiind so since $S_j \meets_d l$ and $c \in S_j$ this gives $c \out l$.

\iind This shows that $f(c)-u \propapart v \imp c \out l$.

\ind This shows that $\forall c\ (c \out l \iff f(c)-u \propapart v)$.

This proves the theorem. \qed }

\bigbreak\f
We have shown how, from a given Euclidean incidence-order geometry $\G$, to
construct an ordered division algebra $\DVR$; from this we can construct a
triple model $\IOG(\DVR) \equiv \iogeom{_0}$ of incidence-order geometry (see
\S0.22 and \S2.12). These two geometries are closely related: the following
theorems show that the coordinate function $f$ maps the points of one to the
points of the other, preserving relevant relations. In theorem~7.23 we shall
show that this gives an isomorphism of geometries.

\theorem 3.68. For any coordinate frame $(a,b_1,b_2,b_3)$, with coordinate
function $f:\P\to DVR^3$,

\item{(i)} $\forall c,d,e\ (c,d,e \cl \iff f(d)-f(c) \propapart
f(e)-f(c))$,

\item{(ii)} $\forall c,d,e\ (\B(c,d,e) \iff \B_0(f(c),f(d),f(e)))$.

\indentedlayout{

\proof

Consider any coordinate frame $(a,b_1,b_2,b_3)$, with coordinate function
$f:\P\to DVR^3$.

\ind (i)

\ind Consider any points $c,d,e$.

\iind Define $u \equiv f(c)$ and $v \equiv f(d)-f(c)$.

\iind Suppose $c,d,e$ are contralinear.

\iiind Then $c \apart d$, so define the line $l \equiv cd$.

\iiind Since $e \out cd$ theorem~3.67(iii) gives $f(d)-f(c) = v
\propapart f(e)-f(c)$.

\iind This shows that $c,d,e \cl \imp f(d)-f(c) \propapart
f(e)-f(c)$.

\iind Conversely suppose $f(d)-f(c) \propapart f(e)-f(c)$.

\iiind Then $f(d)-f(c) \apart \0$,

\iiind so $c \apart d$,

\iiind so define the line $l \equiv cd$.

\iiind Then since $v = f(d)-f(c) \propapart f(e)-u$ theorem~3.67(iii)
gives $e \out cd$,

\iiind i.e., $c,d,e$ are contralinear.

\iind This shows that $f(d)-f(c) \propapart f(e)-f(c) \imp c,d,e
\cl$.

\ind This shows that $\forall c,d,e\ (c,d,e \cl \iff f(d)-f(c)
\propapart f(e)-f(c))$.

\medbreak

\ind (ii)

\ind Consider any points $c,d,e$.

\iind Define the coordinate functions $f_1,f_2,f_3$ on the axes $l_1,l_2,l_3$.

\iind Define $(c_1,c_2,c_3) \equiv \pi(c)$ and $(d_1,d_2,d_3) \equiv \pi(d)$
and $(e_1,e_2,e_3) \equiv \pi(e)$.

\iind Suppose $\B(c,d,e)$.

\iiind Then $c,d,e \in l$, where $l \equiv cd$,

\iiind and $c \apart e$, so $f(c) \apart f(e)$.

\iiind By theorem~3.61(ii) $P_1; P_2; P_3 \meets l$.

\iiind Suppose $P_1 \meets l$.

\iiiind Then by theorem~3.64(vi) $\B(c_1,d_1,e_1)$,

\iiiind so by theorem~3.54(vi) $f_1(c_1) < f_1(d_1) < f_1(e_1)
\OR f_1(c_1) > f_1(d_1) > f_1(e_1)$.

\iiiind By theorem~3.67(ii) choose $t:DVR$ such that $f(d) = f(c) +
t(f(e)-f(c))$.

\iiiind Then, taking the first components of these triples, $f_1(d_1) = f_1(c_1)
+ t(f_1(e_1)-f_1(c_1))$.

\iiiind Suppose $f_1(c_1) < f_1(d_1) < f_1(e_1)$.

\iiiiind Then $0 < f_1(d_1)-f_1(c_1) < f_1(e_1)-f_1(c_1)$,

\iiiiind i.e., $0 < t(f_1(e_1)-f_1(c_1)) < f_1(e_1)-f_1(c_1)$,

\iiiiind so $0 < t < 1$.

\iiiind This shows that $f_1(c_1) < f_1(d_1) < f_1(e_1) \imp 0 < t < 1$.

\iiiind Similarly $f_1(c_1) > f_1(d_1) > f_1(e_1) \imp 0 < t < 1$.

\iiiind Thus in both cases $0 < t < 1$.

\iiiind We also have $f(d) = (1-t)f(c) + tf(e)$,

\iiiind so by theorem~0.62(i) $\B_0(f(c),f(d),f(e))$.

\iiind This shows that $P_1 \meets l \imp \B_0(f(c),f(d),f(e))$.

\iiind The same conclusion follows from $P_2 \meets l$ and from
$P_3 \meets l$.

\iiind Thus in all three cases $\B_0(f(c),f(d),f(e))$.

\iind This shows that $\B(c,d,e) \imp \B_0(f(c),f(d),f(e))$.

\iind Conversely suppose $\B_0(f(c),f(d),f(e))$.

\iiind Then $f(c) \apart f(e)$,

\iiind so by theorem~3.66(i) $c \apart e$.

\iiind Choose the line $l \equiv ce$.

\iiind By theorem~0.62(i) choose $t:DVR$ such that $0 < t < 1$ and
$f(d) = (1-t)f(c) + tf(e)$.

\iiind Then $f(d)-f(c) = t(f(e)-f(c))$,

\iiind so $f(d)-f(c) \propto f(e)-f(c)$,

\iiind so by part~(i) $c,d,e$ are not contralinear, i.e., $d \in l$.

\iiind Since $f(c) \apart f(e)$ we have $f_1(c_1) \apart f_1(e_1) \OR
f_2(c_2) \apart f_2(e_2) \OR f_3(c_3) \apart f_3(e_3)$.

\iiind Suppose $f_1(c_1) \apart f_1(e_1)$.

\iiiind Suppose $f_1(c_1) < f_1(e_1)$.

\iiiiind Then $0 < t(f_1(e_1)-f_1(c_1)) < f_1(e_1)-f_1(c_1)$,

\iiiiind but $f_1(d_1)-f_1(c_1) = t(f_1(e_1)-f_1(c_1))$,

\iiiiind so $0 < f_1(d_1)-f_1(c_1) < f_1(e_1)-f_1(c_1)$,

\iiiiind i.e., $f_1(c_1) < f_1(d_1) < f_1(e_1)$,

\iiiiind so by theorem~3.54(vi) $\B(c_1,d_1,e_1)$,

\iiiiind so by theorem~3.64(vi) $\B(c,d,e)$.

\iiiind This shows that $f_1(c_1) < f_1(e_1) \imp \B(c,d,e)$.

\iiiind Similarly $f_1(c_1) > f_1(e_1) \imp \B(c,d,e)$.

\iiiind Thus in both cases $\B(c,d,e)$.

\iiind This shows that $f_1(c_1) \apart f_1(e_1) \imp \B(c,d,e)$.

\iiind The same conclusion follows from $f_2(c_2) \apart f_2(e_2)$ and from
$f_3(c_3) \apart f_3(e_3)$.

\iiind Thus in all three cases $\B(c,d,e)$.

\iind This shows that $\B_0(f(c),f(d),f(e)) \imp \B(c,d,e)$.

\ind This shows that $\forall c,d,e\ (\B(c,d,e) \iff \B_0(f(c),f(d),f(e)))$.

This proves the theorem. \qed }

\theorem 3.69. For any coordinate frame $(a,b_1,b_2,b_3)$, with coordinate
function $f:\P\to DVR^3$, and any contralinear points $a^*,b^*,\allowbreak c^*$,
giving a coordinate function $f^*$ on the plane $P \equiv a^*b^*c^*$, if we
define $u \equiv f(a^*)$ and $v \equiv f(b^*)-f(a^*)$ and $w \equiv
f(c^*)-f(a^*)$, then

\item{(i)} $\forall c\ \forall x,y:DVR\ (c \in P \and f^*(c) = (x,y) \iff
f(c) = u+xv+yw)$,

\item{(ii)} $\forall c\ (c \in P \iff \exists x,y:DVR\ f(c) = u+xv+yw)$,

\item{(iii)} $\forall z\!\apart\!\0\ (v\cdot z, w\cdot z = 0 \imp \forall
c\ (c \out P \iff f(c)\cdot z \apart u\cdot z))$,

\item{(iv)} $\forall c\ (c \out P \iff (f(c)-u,v,w) \spans)$.

\indentedlayout{

\proof

Consider any coordinate frame $(a,b_1,b_2,b_3)$, with coordinate function $f:\P
\to DVR^3$, and any contravariant points $a^*,b^*,c^*$.

\ind Define the coordinate function $f^*$ on the plane $P \equiv a^*b^*c^*$,

\ind and $u \equiv f(a^*)$ and $v \equiv f(b^*)-f(a^*)$ and $w \equiv
f(c^*)-f(a^*)$.

\ind The points $a^*,b^*$ define a coordinate function $f_1$ on the line
$a^*b^*$, and the points $a^*,c^*$ define a coordinate function $f_2$ on the
line $a^*c^*$.

\ind Since $a^*,b^*,c^*$ are contralinear theorem~3.68(i) gives $v \propapart
w$.

\ind (i)

\ind Consider any point $c$ and any $x,y:DVR$.

\iind Choose the points $c_1 \equiv f_1\inv(x) \in a^*b^*$ and $c_2 \equiv
f_2\inv(y) \in a^*c^*$.

\iind By theorem~3.67(i) $f(c_1) = u+xv$ and $f(c_2) = u+yw$.

\iind Suppose $c \in P$ and $f^*(c)=(x,y)$.

\iiind This means $\vec{a^*}c = \vec{a^*}{c_1} + \vec{a^*}{c_2}$,

\iiind so by theorem~3.66(iv) $f(c)-f(a^*) = f(c_1)-f(a^*) + f(c_2)-f(a^*)$,

\iiind so $f(c) = u+xv+yw$.

\iind This shows that $c \in P \and f^*(c)=(x,y) \imp f(c) = u+xv+yw$.

\iind Conversely suppose $f(c) = u+xv+yw$.

\iiind Then $f(c)-f(a^*) = f(c_1)-f(a^*) + f(c_2)-f(a^*)$,

\iiind so by theorem~3.66(iv) $\vec{a^*}c = \vec{a^*}{c_1} + \vec{a^*}{c_2}$,

\iiind so by theorem~3.27(x) $c \in P$,

\iiind so $f^*(c) = (f_1(c_1),f_2(c_2)) = (x,y)$.

\iind This shows that $f(c) = u+xv+yw \imp c \in P \and f^*(c) = (x,y)$.

\ind This shows that $\forall c\ \forall x,y:DVR\ (c \in P \and f^*(c) = (x,y)
\iff f(c) = u+xv+yw)$.

\medbreak

\ind (ii) follows immediately from (i).

\medbreak

\ind (iii)

\ind Consider any triple $z\apart\0$ such that $v\cdot z, w\cdot z = 0$.

\iind Consider any point $c$.

\iiind Suppose $c \out P$.

\iiiind Define the triple $u' \equiv f(c)$.

\iiiind Since $z \apart \0$ we have $z_1;z_2;z_3 \apart 0$.

\iiiind Suppose $z_1 \apart 0$.

\iiiiind Choose a point $d \equiv f\inv(u'_1-((u'-u)\cdot z)z_1\inv,
u'_2,u'_3)$.

\iiiiind Then $(f(d)-u) \cdot z = (u'_1-((u'-u)\cdot z)z_1\inv) z_1 +
u'_2 z_2 + u'_3 z_3 - u\cdot z = u'\cdot z - (u'-u)\cdot z - u\cdot z = 0$,

\iiiiind so by theorem~0.53(iii) choose $x,y:\R$ such that $f(d)-u = xv+yw$.

\iiiiind Then by part~(ii) $d \in P$,

\iiiiind so $c \apart d$,

\iiiiind so $f(c) \apart f(d)$,

\iiiiind so $u'_1 \apart u'_1-((u'-u)\cdot z)z_1\inv$,

\iiiiind so $f(c)\cdot z = u'\cdot z \apart u\cdot z$.

\iiiind This shows that $z_1 \apart 0 \imp f(c)\cdot z \apart u\cdot z$.

\iiiind Similarly $z_2 \apart 0 \imp f(c)\cdot z \apart 0$ and $z_3 \apart 0
\imp f(c)\cdot z \apart u\cdot z$.

\iiiind Thus in all cases $f(c)\cdot z \apart u\cdot z$.

\iiind This shows that $c \out P \imp f(c)\cdot z \apart u\cdot z$.

\iiind Conversely suppose $f(c)\cdot z \apart u\cdot z$.

\iiiind Consider any point $d\from P$.

\iiiiind By part~(ii) choose $x,y:\R$ such that $f(d) = u+xv+yw$.

\iiiiind Then $(f(d)-u)\cdot z = x(v\cdot z) + y(w\cdot z) = 0$,

\iiiiind so $f(d)\cdot z = u\cdot z \apart f(c)\cdot z$,

\iiiiind so $f(d) \apart f(c)$,

\iiiiind so $d \apart c$.

\iiiind This shows that $\forall d\from P\ d \apart c$.

\iiiind Hence by the closest-point hypothesis (pwCPH) $c \out P$.

\iiind This shows that $f(c)\cdot z \apart u\cdot z \imp c \out P$.

\iind This shows that $\forall c\ (c \out P \iff f(c)\cdot z \apart u\cdot
z)$.

\ind This shows that $\forall z\!\apart\!\0\ (v\cdot z, w\cdot z = 0 \imp
\forall c\ (c \out P \iff f(c)\cdot z \apart u\cdot z))$.

\medbreak

\ind (iv)

\ind Since $v \propapart w$, by theorem~0.53(i) choose a triple $z \apart \0$
such that $v \cdot z, w \cdot z = 0$.

\ind For any point $c$,
$$\eqqalign\quad{
c \out P
&\iff f(c) \cdot z \apart u \cdot z &\text{by condition~(c)} \cr
&\iff (f(c)-u) \cdot z \apart 0 &\cr
&\iff (f(c)-u,v,w) \spans &\text{by theorem~0.54(iv).} \cr
}$$

\ind This is part~(iv).

This proves the theorem. \qed }

\theorem 3.70. For any coordinate frame $(a,b_1,b_2,b_3)$, with coordinate
function $f:\P\to DVR^3$,

\item{} $\forall a^*,b^*,c^*,d^*\ (a^*,b^*,c^*,d^* \cp \iff \newline
(f(b^*)-f(a^*),\,f(c^*)-f(a^*),\,f(d^*)-f(a^*)) \spans)$.

\indentedlayout{

\proof

Consider any points $a^*,b^*,c^*,d^*$.

\ind Define $u \equiv f(a^*)$ and $v \equiv f(b^*)-f(a^*)$ and $w \equiv
f(c^*)-f(a^*)$.

\ind Suppose $a^*,b^*,c^*,d^*$ are contraplanar.

\iind Then $a^*,b^*,c^*$ are contralinear, so they define a plane $P \equiv
a^*b^*c^*$.

\iind Then $d^* \out P$,

\iind so by theorem~3.69(iv) $(f(d^*)-u, v, w)$ spans,

\iind so $(f(b^*)-f(a^*),\,f(c^*)-f(a^*),\,f(d^*)-f(a^*))$ spans.

\ind This shows that $a^*,b^*,c^*,d^* \cp \imp
(f(b^*)-f(a^*),\,f(c^*)-f(a^*),\,f(d^*)-f(a^*)) \spans$.

\ind Conversely suppose $(f(b^*)-f(a^*),\,f(c^*)-f(a^*),\,f(d^*)-f(a^*))
\spans$.

\iind Then by theorem~0.54(ii) $f(b^*)-f(a^*) \propapart f(c^*)-f(a^*)$,

\iind so by theorem~3.68(i) $a^*,b^*,c^*$ are contralinear,

\iind so they define a plane $P \equiv a^*b^*c^*$.

\iind Now $(f(d^*)-u,v,w)$ spans, so by theorem~3.69(iv) $d^* \out P$,

\iind i.e., $a^*,b^*,c^*,d^*$ are contraplanar.

\ind This shows that $(f(b^*)-f(a^*),\,f(c^*)-f(a^*),\,f(d^*)-f(a^*))
\spans \imp a^*,b^*,c^*,d^* \cp$.

This shows that $\forall a^*,b^*,c^*,d^*\ (a^*,b^*,c^*,d^* \cp \iff \newline
(f(b^*)-f(a^*),\,f(c^*)-f(a^*),\,f(d^*)-f(a^*)) \spans)$. \qed }

\subhead{3.9. Triple models}
In this section we consider $\IOG(\Cal R)\equiv\iogeom{_0}$, the triple model of
incidence-order geometry, defined in \S0.22, based on any substantial ordered
division algebra $\Cal R \equiv\orf{}$. The words \ic{point}, \ic{line} and
\ic{plane} mean element of $\P_0$, element of $\L_0$, and element of $\Pl_0$,
respectively; we drop the $0$ subscripts on $\out_0, \in_0, \B_0$. Variables
denote points, lines and planes in the usual way.

\theorem 3.71. For any substantial ordered division algebra $\Cal R$,
$\IOG(\Cal R)$, is Euclidean.

\indentedlayout{

\proof

\medbreak
\i{Axiom 3.1}

Consider any line $l \equiv (b,c)$ and any point $a \out l$.

\ind Then $a-b \propapart c-b$.

\ind so by theorem~0.53(i) choose a triple $p\apart\0$ such that $(a-b)\cdot
p,\ (c-b)\cdot p = 0$.

\ind Define the plane $P \equiv (p_1,p_2,p_3, a \cdot p)$.

\ind Choose a point $d \equiv a+c-b$.

\ind Since $b \apart c$, we have $d \apart a$,

\ind so choose the line $m \equiv (a,d)$.

\ind Then $b \cdot p,\, c \cdot p = a \cdot p = P_4$

\ind and $d \cdot p = a \cdot p + c \cdot p - b \cdot p = P_4$,

\ind so $a,b,c,d \in P$,

\ind so $l,m \liesin P$.

\ind Thus $\exists P\ l,m \liesin P$.

\ind Consider any points $e \from l$ and $f \from m$.

\iind Then $b-e \propto e-b \propto c-b$,

\iind and $f-a \propto d-a = c-b$,

\iind so by theorem~0.45(ii) $f-a+b-e \propto c-b$;

\iind and, since $a-b \propapart c-b$, theorem~0.45(v) gives $f-e \propapart
c-b$,

\iind so by theorem~0.44(i) $f-e \apart \0$,

\iind so $e \apart f$.

\ind This shows that $\forall e\from l\ \forall f\from m\ e \apart f$,

\ind so $l \parallel m$.

\ind Thus $\exists m\ (a \in m \and l \parallel m)$.

This shows that $\forall l\ \forall a\out l\ \exists m\ (a \in m \and l
\parallel m)$.

\medbreak
\i{Axiom 3.2}

Consider any plane $P$ and any lines $l \equiv (a,b),\, m \equiv (c,d),\ n
\equiv (e,f) \liesin P$ such that $l \meets n$.

\ind Define the triple $p \equiv (P_1,P_2,P_3) \apart \0$.

\ind Now $a,b,c,d,e,f \in P$, so $a \cdot p,\, b \cdot p,\, c \cdot p,\, d
\cdot p,\, e \cdot p,\, f \cdot p = P_4$.

\ind By theorem~1.24(i) $b-a \propapart f-e$,

\ind so, since $d-c \apart \0$, theorem~0.44(c$'$) gives $b-a \propapart d-c
\OR d-c \propapart f-e$.

\ind If $b-a \propapart d-c$ then by theorem~1.24(i) $l \meets m$.

\ind If $d-c \propapart f-e$ then by theorem~1.24(i) $m \meets n$.

\ind Thus $l \meets m \OR m \meets n$.

This shows that $\forall P\ \forall l,m,n\liesin P\ (l \meets n \imp l \meets m
\OR m \meets n)$.

Thus the Euclidean axioms~3.1 and 3.2 are satisfied. \qed }

\theorem 3.72.

\item{(i)} $\forall l\equiv(a,b)\ \forall m\equiv(c,d)\ (l \preparallel m \iff
b-a \propto d-c)$

\item{(ii)} $\forall P\ \forall l\equiv(a,b)\ (P \preparallel l \iff
(b-a) \cdot (P_1,P_2,P_3) = 0)$

\item{(iii)} $\forall P,Q\ (P \preparallel Q \iff (P_1,P_2,P_3)
\propfrom (Q_1,Q_2,Q_3))$

\indentedlayout{

\proof

(i)

Consider any lines $l \equiv (a,b)$ and $m \equiv (c,d)$.

\ind Suppose $l \preparallel m$.

\iind Choose a line $n \equiv (e,f)$ such that $l,m \parallel n$.

\iind Then by theorem~2.119(i) $b-a \propto f-e \propto d-c$,

\iind so since $f-e \apart \0$ theorem~0.44(v) gives $b-a \propto d-c$.

\ind This shows that $l \preparallel m \imp b-a \propto d-c$.

\ind Conversely suppose $b-a \propto d-c$.

\iind By theorem~2.10(ii) choose a point $e \out l,m$,

\iind and define the point $f \equiv e + b - a$.

\iind Then $f-e = b-a \propto d-c$,

\iind and $e \apart f$, so define the line $n \equiv (e,f)$.

\iind Since $e \out l$ we have $b-a \propapart e-a$,

\iind so by theorem~2.119(i) $l \parallel n$.

\iind Since $e \out m$ we have $d-c \propapart e-c$,

\iind so by theorem~2.119(i) $m \parallel n$.

\iind Thus $l \preparallel m$.

\ind This shows that $b-a \propto d-c \imp l \preparallel m$.

This shows that $\forall l\equiv(a,b)\ \forall m\equiv(c,d)\ (l \preparallel m
\iff b-a \propto d-c)$.

\medbreak

(ii)

For any plane $P$ and line $l \equiv (a,b)$,
$$\eqqalign\quad{
P \preparallel l &\iff \NOT\; P \meets l &\text{by theorem~3.6(iii)} \cr
&\iff \NOT\; (b-a)\cdot(P_1,P_2,P_3) \apart 0 &\text{by theorem~1.24(ii)} \cr
&\iff (b-a)\cdot(P_1,P_2,P_3) = 0. &\cr
}$$

\medbreak

(iii)

For any planes $P$ and $Q$,
$$\eqqalign\quad{
P \preparallel Q &\iff \NOT\; P \meets Q &\text{by theorem~3.5(v)} \cr
&\iff \NOT\; (P_1,P_2,P_3) \propfromapart (Q_1,Q_2,Q_3)
&\text{by theorem~1.24(iii)} \cr
&\iff (P_1,P_2,P_3) \propfrom (Q_1,Q_2,Q_3) &\text{by theorem~0.44 (reversed).}
\cr
}$$
\qed }

\theorem 3.73.

\item{(i)} $\forall a,b,c,d\ (\vec ab =_1 \vec cd \iff b-a = d-c \and b-a
\propapart c-a)$

\item{(ii)} $\forall a,b,c,d\ (\vec ab =_2 \vec cd \iff b-a = d-c \apart \0)$

\item{(iii)} $\forall a,b,c,d\ (\vec ab = \vec cd \iff b-a = d-c)$

\item{(iv)} $\forall a,b,c,d\ (\vec ab \apart \vec cd \iff b-a \apart d-c)$

\indentedlayout{

\proof

(i)

Consider any points $a,b,c,d$.

\ind Suppose $\vec ab =_1 \vec cd$.

\iind Then $a,d \apart b,c$ and $ab \parallel cd$ and $ac \parallel bd$,

\iind so by theorem~2.119(i) $b-a \propto d-c$ and $c-a \propto d-b$ and $b-a
\propapart c-a$,

\iind so by theorem~0.43(ii) $b-a,\, c-a \apart \0$,

\iind so choose $s,t:\R$ such that $s(b-a) = d-c$ and $t(c-a) = d-b$.

\iind Then $(s-1)(b-a) + (1-t)(c-a) = (d-c) - (b-a) + (c-a) - (d-b) = 0$.

\iind By theorem~0.52(iv) $(b-a,c-a)$ is linearly independent,

\iind so $s-1,\ 1-t = 0$,

\iind so $b-a = d-c$.

\ind This shows that $\vec ab =_1 \vec cd \imp b-a = d-c \and b-a \propapart
c-a$.

\ind Conversely suppose $b-a = d-c$ and $b-a \propapart c-a$.

\iind By theorem~0.43(ii) $b-a,\, c-a \apart \0$,

\iind so $a \apart b,c$,

\iind so $d \apart b,c$.

\iind Also $b-a \propto b-a = d-c$ and $c-a \propto c-a = d-b$,

\iind so by theorem~2.119(i) $ab \parallel cd$ and $ac \parallel bd$.

\iind Thus $\vec ab =_1 \vec cd$.

\ind This shows that $b-a = d-c \and b-a \propapart c-a \imp \vec ab =_1 \vec
cd$.

This shows that $\forall a,b,c,d\ (\vec ab =_1 \vec cd \iff b-a = d-c \and b-a
\propapart c-a)$.

\medbreak

(ii)

Consider any points $a,b,c,d$.

\ind Suppose $\vec ab =_2 \vec cd$.

\iind Choose points $e,f$ such that $\vec ab =_1 \vec ef$ and $\vec ef =_1
\vec cd$.

\iind Then by part~(i) $b-a = f-e = d-c$,

\iind and by theorem~3.24(vii) $c \apart d$, so $d-c \apart \0$.

\ind This shows that $\vec ab =_2 \vec cd \imp b-a = d-c \apart \0$.

\ind Conversely suppose $b-a = d-c \apart \0$.

\iind Then $a \apart b$ and $c \apart d$,

\iind so by theorem~2.10(ii) choose a point $e \out ab,cd$,

\iind and define a point $f \equiv e+b-a$.

\iind Then $f-e = b-a = d-c$,

\iind and $b-a \propapart e-a$ and $f-e = d-c \propapart e-c \propto c-e$,

\iind so $\vec ab =_1 \vec ef$ and $\vec ef =_1 \vec cd$,

\iind so $\vec ab =_2 \vec cd$.

\ind This shows that $b-a = d-c \apart \0 \imp \vec ab =_2 \vec cd$.

This shows that $\forall a,b,c,d\ (\vec ab =_2 \vec cd \iff b-a = d-c \apart
\0)$.

\medbreak

(iii)

Consider any points $a,b,c,d$.

\ind Suppose $\vec ab = \vec cd$.

\iind Choose points $e,f$ such that $\vec ae =_2 \vec cf$ and $\vec eb =_2 \vec
fd$.

\iind Then by part~(ii) $e-a = f-c$ and $b-e = d-f$,

\iind so, adding, $b-a = d-c$.

\ind This shows that $\vec ab = \vec cd \imp b-a = d-c$.

\ind Conversely suppose $b-a = d-c$.

\iind By theorem~2.7(vi) choose a point $e \apart a,b$,

\iind and define a point $f \equiv e+c-a$.

\iind Then $e-a = f-c$ and $b-e = (b-a)-(e-a) = (d-c)-(f-c) = d-f$,

\iind and $e-a,\ b-e \apart \0$,

\iind so by part~(ii) $\vec ae =_2 \vec cf$ and $\vec eb =_2 \vec fd$,

\iind so $\vec ab = \vec cd$.

\ind This shows that $b-a = d-c \imp \vec ab = \vec cd$.

This shows that $\forall a,b,c,d\ (\vec ab = \vec cd \iff b-a = d-c)$.

\medbreak

(iv)

Consider any points $a,b,c,d$.

\ind Suppose $\vec ab \apart \vec cd$.

\iind Choose a point $e$ such that $\vec ab = \vec ce$ and $e \apart d$.

\iind By part~(iii) $b-a = e-c \apart d-c$.

\ind This shows that $\vec ab \apart \vec cd \imp b-a \apart d-c$.

\ind Conversely suppose $b-a \apart d-c$.

\iind Define the point $e \equiv c+b-a$.

\iind Then $e-c = b-a \apart d-c$,

\iind so by part~(iii) $\vec ab = \vec ce$ and $e \apart d$,

\iind so $\vec ab \apart \vec cd$.

\ind This shows that $b-a \apart d-c \imp \vec ab \apart \vec cd$.

This shows that $\forall a,b,c,d\ (\vec ab \apart \vec cd \iff b-a \apart d-c)$.
\qed }

\defn In view of theorem~3.73(iii) we define a function $F$ from vectors to
triples by
$$ \forall a,b\ F(\vec ab) \equiv b-a. $$

\theorem 3.74.

\item{(i)} $F$ is a positive bijection

\item{(ii)} $F(\0) = \0$

\item{(iii)} $\forall\u,\v\ F(\u+\v) = F(\u)+F(\v)$

\item{(iv)} $\forall\u\ F(-\u) = -F(\u)$

\item{(v)} $\forall\v\ \forall n:\Z\ F(n\v) = \rat n F(\v)$.

\item{(vi)} $\forall\u,\v\ (\u \propapart \v \iff F(\u) \propapart
F(\v))$

\item{(vii)} $\forall\u,\v\ (\u \propto \v \iff \u,\v \apart \0 \and F(\u)
\propto F(\v))$

\item{(viii)} $\forall\u,\v\ (\u \isosense \v \iff F(\u) \isosense F(\v))$

\medskip\f
where $\propapart,\propto,\isosense$ on the left-hand sides are the relations on
vectors defined in \S3.4 and $\propapart,\propto,\isosense$ on the right-hand
sides are the relations on tuples defined in \S0.21.

\indentedlayout{

\proof

(i)

By theorem~3.73(iv) $F$ respects apartness and is two-to-two (positively
injective).

Consider any tuple $u$.

\ind $u$ can be consider as a point, $b$, of $\IOG(\Cal R)$.

\ind The zero tuple $\0$ is also a point, $a$, of $\IOG(\Cal R)$.

\ind Then $F(\vec ab) = b-a = u$.

\ind Thus $\exists\u\ F(\u) = u$.

This shows that $\forall u\ \exists\u\ F(\u) = u$, i.e., $F$ is surjective.

Thus $F$ is a positive bijection.

\medbreak

(ii)

For some point $a$, $F(\0) \equiv F(\vec aa) = a-a = \0$.

\medbreak

(iii)

Consider any vectors $\u\equiv\vec ab$ and $\v\equiv\vec cd$.

\ind Then $\u+\v \equiv \vec ae$, where $e$ is the point such that $\vec cd =
\vec be$,

\ind so by theorem~3.73(iii) $F(\u+\v) \equiv F(\vec ae) = e-a = (b-a) + (e-b)
= (b-a) + (d-c) = F(\u) + F(\v)$.

This shows that $\forall\u,\v\ F(\u+\v) = F(\u)+F(\v)$.

\medbreak

(iv)

Consider any vector $\u\equiv\vec ab$.

\ind Then $F(-\u) \equiv F(\vec ba) = a-b = -(b-a) \equiv -F(\u)$.

This shows that $\forall\u\ F(-\u) = -F(\u)$.

\medbreak

(v)

Consider any vector $\v$.

\ind Part~(ii) gives $F(0\v) = F(\0) = \0 = \rat 0 F(\v)$.

\ind Then induction using part~(iii) gives $\forall n:\Z^+\ F(n\v) = \rat
n F(\v)$.

\ind For any $n:\Z^+$, part~(iv) gives $F((-n)\v) \equiv F(n(-\v)) = \rat n
F(-\v) = -\rat n F(\v) = \rat{-n} F(\v)$.

This shows that $\forall\v\ \forall n:\Z\ F(n\v) = \rat n F(\v)$.

\medbreak

(vi)

Consider any vectors $\u\equiv\vec ab$ and $\v \equiv \vec cd$.

\ind Define the point $e \equiv a+d-c$.

\ind Then $d-c = e-a$,

\ind so by theorem~3.73(iii) $\v \equiv \vec cd = \vec ae$.

\ind Suppose $\u \propapart \v$.

\iind Then by definition of $\propapart$ the points $a,b,e$ are contralinear,

\iind so by theorem~1.23(i) $F(\u) = b-a \propapart e-a = d-c = F(\v)$.

\ind This shows that $\u \propapart \v \imp F(\u) \propapart F(\v)$.

\ind Conversely suppose $F(\u) \propapart F(\v)$.

\iind Then $b-a = F(\u) \propapart F(\v) = d-c = e-a$,

\iind so by theorem~1.23(i) the points $a,b,e$ are contralinear,

\iind so $\u \equiv \vec ab \propapart \vec cd \equiv \v$.

\ind This shows that $F(\u) \propapart F(\v) \imp \u \propapart \v$.

This shows that $\forall\u,\v\ (\u \propapart \v \iff F(\u) \propapart F(\v))$.

\medbreak

(vii)

Consider any vectors $\u\equiv\vec ab$ and $\v \equiv \vec cd$.

\ind Define the point $e \equiv a+d-c$.

\ind Then $d-c = e-a$,

\ind so by theorem~3.73(iii) $\v \equiv \vec cd = \vec ae$.

\ind Suppose $\u \propto \v$.

\iind By definition of $\propto$ this means $a \apart b,e$ and $ab = ae$,

\iind so $c \apart d$,

\iind so $\u,\v \apart \0$,

\iind and by theorem~0.60(iii) $F(\u) = b-a \propto e-a = d-c = F(\v)$.

\ind This shows that $\vec ab \propto \vec cd \imp \u,\v \apart \0
\and F(\u) \propto F(\v)$.

\ind Conversely suppose $\u,\v \apart \0$ and $F(\u) \propto F(\v)$.

\iind Then $a \apart b$ and $c \apart d$,

\iind and $b-a = F(\u) \propto F(\v) = d-c = e-a$,

\iind so $a \apart e$ and $e \in ab$,

\iind so $ab = ae$,

\iind so $\u \equiv \vec ab \propto \vec cd \equiv \v$.

\ind This shows that $\u,\v \apart \0 \and F(\u) \propto F(\v) \imp
\u \propto \v$.

This shows that $\forall\u,\v\ (\u \propto \v \iff \u,\v \apart \0 \and F(\u)
\propto F(\v))$.

\medbreak

(viii)

Consider any vectors $\u\equiv\vec ab$ and $\v$.

\ind By theorem~3.25(i) choose the point $c$ such that $\v = \vec ac$.

\ind Then
$$\eqqalign\quad{
F(\u) \isosense F(\v) &\iff b-a \isosense c-a &\cr
&\iff b \sim_a c &\text{by theorem~2.118(i)} \cr
&\iff \u \isosense \v. &\cr
}$$

This shows that $\forall\u,\v\ (\u \isosense \v \iff F(\u) \isosense F(\v))$.
\qed }

\theorem 3.75.

\item{(i)} $\forall\u,\v,\x,\y\ (\propA\u\v\x\y \iff F(\u) \propapart F(\x)
\and \exists t\!\apart\!0\ (F(\u)=tF(\v) \and F(\x)=tF(\y)))$

\item{(ii)} $\forall\u,\v,\x,\y\ (\propB\u\v\x\y \iff
F(\u),F(\v),F(\x),F(\y)\apart\0 \and \exists t:\R\ (F(\u)=tF(\v) \and
F(\x)=tF(\y)))$

\indentedlayout{

\proof

(i)

Consider any vectors $\u,\v,\x,\y$.

\ind Suppose $\propA\u\v\x\y$.

\iind Then $\u \propto \v$ and $\x \propto \y$ and $\u \propapart \x$ and
$\x-\u \propto \y-\v$,

\iind so by theorem~3.74(vi,vii) $\u,\v,\x,\y,\,\x-\u,\,\y-\v \apart \0$
and $F(\u) \propto F(\v)$ and $F(\x) \propto F(\y)$ and $F(\u) \propapart F(\x)$
and $F(\x-\u) \propto F(\y-\v)$,

\iind so $F(\u),F(\v),F(\x),F(\y),\,F(\x-\u),\,F(\y-\v) \apart \0$,

\iind so choose $s,s',t:\R$ such that $F(\u) = sF(\v)$ and $F(\x) = s'F(\y)$
and $F(\x-\u)=tF(\y-\v)$.

\iind Then $t \apart 0$.

\iind Using theorem~3.74(iii,iv)
$s'F(\y) - sF(\v) = F(\x)-F(\u) = F(\x-\u) = tF(\y-\v) = t(F(\y)-F(\v))$,

\iind so $(t-s)F(\v) + (s'-t)F(\y) = 0$.

\iind Now $F(\v) \propto F(\u) \propapart F(\x) \propto F(\y)$,

\iind so by theorem~0.52(iv) $(F(\v),F(\y))$ is linearly independent,

\iind so $t-s,\, s'-t = 0$,

\iind so $F(\u) = tF(\v)$ and $F(\x) = tF(\y)$.

\iind Thus $\exists t\!\apart\!0\ (F(\u) = tF(\v) \and F(\x) = tF(\y))$.

\ind This shows that $\propA\u\v\x\y \imp F(\u) \propapart F(\x) \and \exists
t\!\apart\!0\ (F(\u) = tF(\v) \and F(\x) = tF(\y))$.

\ind Conversely suppose $F(\u) \propapart F(\x)$ and
$\exists t\!\apart\!0\ (F(\u) = tF(\v) \and F(\x) = tF(\y))$.

\iind Choose such a $t$.

\iind Then $F(\u) = tF(\v) \propto F(\v)$ and $F(\x) = tF(\y) \propto F(\y)$.

\iind By theorem~3.74(vi) $\u \propapart \x$,

\iind so $\u, \x \apart \0$, so $F(\u),F(\x) \apart \0$, so $F(\v), F(\y)
\apart \0$, so $\v, \y \apart \0$,

\iind so by theorem~3.74(vi) $\u \propto \v$ and $\x \propto \y$.

\iind Since $\u \propapart \x$ we have $\u \apart \x$, so $tF(\v) = F(\u)
\apart F(\x) = tF(\y)$,

\iind so $F(\v) \apart F(\y)$, so $\v \apart \y$.

\iind Thus $\x-\u,\, \y-\v \apart \0$.

\iind By theorem~3.74(iii,iv) $F(\x-\u) = F(\x)-F(\u) = tF(\y)-tF(\v) \propto
F(\y)-F(\v) = F(\y-\v)$,

\iind so by theorem~3.74(vii) $\x-\u \propto \y-\v$.

\iind Thus $\propA\u\v\x\y$.

\ind This shows that $F(\u) \propapart F(\x) \and \exists t\!\apart\!0\ (F(\u)
= tF(\v) \and F(\x) = tF(\y)) \imp \propA\u\v\x\y$.

This shows that $\forall\u,\v,\x,\y\ (\propA\u\v\x\y \iff F(\u) \propapart F(\x)
\and \exists t\!\apart\!0\ (F(\u)=tF(\v) \and F(\x)=tF(\y)))$.

\medbreak

(ii)

Consider any vectors $\u,\v,\x,\y$.

\ind Suppose $\propB\u\v\x\y$.

\iind Choose vectors $\w,\z$ such that $\propA\u\v\w\z$ and $\propA\w\z\x\y$.

\iind By part~(i) choose $s \apart 0$ such that $F(\u)=sF(\v)$ and
$F(\w)=sF(\z)$ and $t \apart 0$ such that $F(\w)=tF(\z)$ and $F(\x)=tF(\y)$.

\iind By theorem~3.32(iv) $\u,\v,\z,\x,\y\apart\0$, so
$F(\u),F(\v),F(\z),F(\x),F(\y)\apart\0$,

\iind so, since $sF(\z)=F(\w)=tF(\z)$, this gives $s=t$,

\iind so $\exists t:\R\ (F(\u)=tF(\v) \and F(\x)=tF(\y))$.

\ind This shows that $\propB\u\v\x\y \imp F(\u),F(\v),F(\x),F(\y)\apart\0 \and
\exists t:\R\ (F(\u)=tF(\v) \and F(\x)=tF(\y))$.

\ind Conversely suppose $F(\u),F(\v),F(\x),F(\y)\apart\0$ and $\exists t:\R\
(F(\u)=tF(\v) \and F(\x)=tF(\y))$.

\iind Choose such a $t$.

\iind Then $t \apart 0$.

\iind By theorem~0.44(ix) choose a tuple $w \propapart F(\u),F(\x)$,

\iind and define the tuple $z \equiv t\inv w$.

\iind Since $F$ is a positive bijection choose vectors $\w,\z$ such that
$F(\w)=w$ and $F(\z)=z$.

\iind Thus $F(\w) \propapart F(\u),F(\x)$ and $F(\w)=tF(\z)$,

\iind so by part~(i) $\propA\u\v\w\z$ and $\propA\w\z\x\y$,

\iind so $\propB\u\v\x\y$.

\ind This shows that $F(\u),F(\v),F(\x),F(\y)\apart\0 \and
\exists t:\R\ (F(\u)=tF(\v) \and F(\x)=tF(\y)) \imp \propB\u\v\x\y$.

This shows that $\forall\u,\v,\x,\y\ (\propB\u\v\x\y \iff
F(\u),F(\v),F(\x),F(\y)\apart\0 \and \exists t:\R\ (F(\u)=tF(\v) \and
F(\x)=tF(\y)))$. \qed }

\defn Define a function $F^*:VR\to\R^+$ by
$$ \forall(\u,\v):VR\ \forall t:\R^+\ (F^*(\u,\v) = t \iff F(\u)=tF(\v)). $$

\theorem 3.76.

\item{(i)} $F^*$ is well-defined

\item{(ii)} $F^*$ is a positive bijection

\item{(iii)} $\forall A,B:VR\ (F^*(A) < F^*(B) \iff A < B)$

\item{(iv)} $\forall A,B:VR\ F^*(A+B) = F^*(A)+F^*(B)$

\item{(v)} $\forall A,B:VR\ F^*(A \times B) = F^*(A) \times F^*(B)$

\indentedlayout{

\proof

(i)

Consider any vector ratio $(\u,\v)$.

\ind Then $\u \isosense \v$,

\ind so by theorem~3.74(viii) $F(\u) \isosense F(\v)$,

\ind so $F(\v) \apart \0$.

\ind Choose $t:\R^+$ such that $F(\u) = tF(\v)$.

\ind Consider any $s:\R^+$ such that $F(\u) = sF(\v)$.

\iind Then $sF(\v) = F(\u) = tF(\v)$,

\iind so $s = t$.

\ind This shows that $\forall s:\R^+\ (F(\u) = sF(\v) \imp s = t)$.

\ind Thus $\exists!t:\R^+\ F(\u) = tF(\v)$.

This shows that $F^*:VR\to\R^+$ is well-defined.

\medbreak

(ii)

Consider any vector ratios $A\equiv(\u,\v)$ and $B\equiv(\x,\y)$.

\ind Then $\u\isosense\v$ and $\x \isosense \y$,

\ind so by theorem~3.31(ii) $\u,\v,\x,\y \apart \0$,

\ind so by theorem~3.74(i,ii) $F(\u),F(\v),F(\x),F(\y) \apart \0$.

\ind Choose the $s,t:\R^+$ such that $F(\u)=sF(\v)$ and $F(\x)=tF(\y)$.

\ind Suppose $F^*(\u,\v) = F^*(\x,\y)$.

\iind This means $s=t$,

\iind so by theorem~3.75(ii) $\propB\u\v\x\y$,

\iind so $(\u,\v) = (\x,\y)$.

\ind This shows that $F^*(\u,\v) = F^*(\x,\y) \imp (\u,\v) = (\x,\y)$.

\ind Conversely suppose $(\u,\v) = (\x,\y)$.

\iind Then $\propB\u\v\x\y$,

\iind so by theorem~3.75(ii) choose $t:\R$ such that $F(\u)=tF(\v)$ and
$F(\x)=tF(\y)$.

\iind Then $F^*(\u,\v) = t = F^*(\x,\y)$.

\ind This shows that $(\u,\v) = (\x,\y) \imp F^*(\u,\v) = F^*(\x,\y)$.

This shows that $\forall A,B:VR\ (F^*(A)=F^*(B) \iff A = B)$.~(1)

Consider any vector ratios $A \equiv (\u,\w)$ and $B$.

\ind Then $\u \isosense \w$, so $\w \apart \0$, so $F(\w) \apart \0$.

\ind By theorem~3.38(iii) choose the vector $\v$ such that $\v \isosense \w$
and $B = (\v,\w)$.

\ind Choose the $s,t:\R^+$ such that $F(\u) = sF(\w)$ and $F(\v) = tF(\w)$.

\ind Then
$$\eqqalign\quad{
F^*(A) \apart F^*(B) &\iff F^*(\u,\w) \apart F^*(\v,\w) &\text{by (1)} \cr
&\iff s \apart t &\cr
&\iff sF(\w) \apart tF(\w) &\text{since $F(\w) \apart \0$} \cr
&\iff F(\u) \apart F(\v) & \cr
&\iff \u \apart \v &\text{by theorem~3.74(i)} \cr
&\iff A \apart B &\text{by theorem~3.38(iv).} \cr
}$$

This shows that $\forall A,B:VR\ (F^*(A) \apart F^*(B) \iff A \apart B)$.

Consider any $t:\R^+$.

\ind Choose an arbitrary tuple $v\apart\0$,

\ind and define a tuple $u \equiv tv$.

\ind Since $F$ is surjective choose vectors $\u,\v$ such that $F(\u) = u$ and
$F(\v) = v$.

\ind Then $u \isosense v$,

\ind so by theorem~3.74(viii) $\u \isosense \v$,

\ind so $(\u,\v)$ is a vector ratio and $F^*(\u,\v) = t$.

\ind Thus $\exists A:VR\ F^*(A) = t$.

This shows that $\forall t:\R^+\ \exists A:VR\ F^*(A) = t$, i.e., $F^*$ is
surjective.

Thus $F^*$ is a positive bijection.

\medbreak

(iii)

Consider any vector ratios $A\equiv(\u,\w)$ and $B$.

\ind Then $\u\isosense\w$,

\ind so by theorem~3.31(ii) $\w \apart \0$, so $F(\w) \apart \0$,

\ind so by theorem~3.38(iii) choose the vector $\v$ such that $\v \isosense
\w$ and $B = (\v,\w)$.

\ind Choose the $s,t:\R^+$ such that $F(\u)=sF(\w)$ and $F(\v)=tF(\w)$.

\ind Then
$$\eqqalign\quad{
A < B &\iff \v-\u \isosense \w &\text{by theorem~3.42(vii)} \cr
&\iff F(\v)-F(\u) \isosense F(\w) &\text{by theorem~3.74(iii,iv,viii)} \cr
&\iff (t-s)F(\w) \isosense F(\w) &\cr
&\iff t-s > 0 &\text{by theorem~0.47(iii), since $F(\w) \apart \0$} \cr
&\iff F^*(A) < F^*(B). &\cr
}$$

This shows that $\forall A,B:VR\ (F^*(A) < F^*(B) \iff A < B)$.

\medbreak

(iv)

Consider any vector ratios $A \equiv (\u,\w)$ and $B$.

\ind Then $\u \isosense \w$, so $\w \apart \0$,

\ind so by theorem~3.38(iii) choose the vector $\v$ such
that $\v \isosense \w$ and $B = (\v,\w)$.

\ind Choose the $s,t:\R^+$ such that $F(\u)=sF(\w)$ and $F(\v)=tF(\w)$.

\ind Then $F(\u+\v) = F(\u)+F(\v) = (s+t)F(\w)$,

\ind so by theorem~3.39(ii) $F^*(A+B) = F^*(\u+\v,\w) = s+t = F^*(A)+F^*(B)$.

This shows that $\forall A,B:VR\ F^*(A+B) = F^*(A)+F^*(B)$.

\medbreak

(v)

Consider any vector ratios $A \equiv (\u,\v)$ and $B \equiv (\x,\y)$.

\ind Then $\x \isosense \y$, so $\x \apart \0$,

\ind so by theorem~3.38(iii) choose the vector $\u'$ such that $\u' \isosense
\x$ and $A = (\u',\x)$.

\ind Then $\propB\u\v{\u'}\x$, so $A \times B \equiv (\u',\y)$.

\ind Choose the $s,t:\R^+$ such that $F(\u)=sF(\v)$ and $F(\x)=tF(\y)$.

\ind Then $F^*(\u',\x) = F^*(A) = s$, so $F(\u') = sF(\x) = stF(\y)$,

\ind so $F^*(A \times B) = st = F^*(A) \times F^*(B)$.

This shows that $\forall A,B:VR\ F^*(A \times B) = F^*(A) \times F^*(B)$. \qed }

\defn Define a function $F^\dagger:DVR\to\R$ by
$$ \forall (A,B):DVR\ F^\dagger(A,B) = F^*(A)-F^*(B). $$

\theorem 3.77.

\item{(i)} $\forall A:VR\ F^\dagger(+A) = F^*(A)$

\item{(ii)} $F^\dagger:DVR \to \Cal R$ is an isomorphism of ordered division
algebras.

\indentedlayout{

\proof

(i)

Consider any vector ratio $A$.

\ind Then $+A \equiv (A+C,C)$, for some vector ratio $C$,

\ind so $F^\dagger(+A) = F^*(A+C)-F^*(C) = F^*(A)+F^*(C)-F^*(C) = F^*(A)$.

This shows that $\forall A:VR\ F^\dagger(+A) = F^*(A)$.

\medbreak

(ii)

We first show that $F^\dagger$ is a monomorphism. There are three conditions to
check.

\under{(a) $\forall x,y\from DVR\ (F^\dagger(x) < F^\dagger(y) \iff x < y)$}

For any directed vector ratios $x \equiv (A,B)$ and $y \equiv (C,D)$,
$$\eqqalign\quad{
F^\dagger(A,B) < F^\dagger(C,D)
&\iff F^*(A)-F^*(B) < F^*(C)-F^*(D) &\cr
&\iff F^*(A)+F^*(D) < F^*(B)+F^*(C) &\cr
&\iff F^*(A+D) < F^*(B+C) &\text{by theorem~3.76(iv)} \cr
&\iff A+D < B+C &\text{by theorem~3.76(iii)} \cr
&\iff (A,B) < (C,D). &\cr
}$$

\under{(b) $\forall x,y\from DVR\ F^\dagger(x+y) = F^\dagger(x) + F^\dagger(y)$}

For any directed vector ratios $x \equiv (A,B)$ and $y \equiv (C,D)$,
$$\eqqalign\quad{
F^\dagger((A,B)+(C,D))
&\equiv F^\dagger(A+C,B+D) &\cr
&\equiv F^*(A+C)-F^*(B+D) &\cr
&= F^*(A)+F^*(C)-F^*(B)-F^*(D) &\text{by theorem~3.76(iv)} \cr
&= F^\dagger(A,B)+F^\dagger(C,D). & \cr
}$$

\under{(c) $\forall x,y\from DVR\ F^\dagger(x \times y) = F^\dagger(x) \times
F^\dagger(y)$}

For any directed vector ratios $x \equiv (A,B)$ and $y \equiv (C,D)$,
$$\eqqalign\quad{
&F^\dagger((A,B)\times(C,D))
&\cr
&\equiv F^\dagger(A\times C+B\times D, A\times D+B\times C) &\cr
&\equiv F^*(A\times C+B\times D) - F^*(A\times D+B\times C) &\cr
&= F^*(A)\times F^*(C) + F^*(B)\times F^*(D) -
F^*(A)\times F^*(D) - F^*(B)\times F^*(C)
&\cr&
&\hskip-50pt\text{by theorem~3.76(iv,v)} \cr
&= (F^*(A)-F^*(B)) \times (F^*(C)-F^*(D)) &\cr
&\equiv F^\dagger(A,B) \times F^\dagger(C,D). &\cr
}$$

Thus $F^\dagger$ is a monomorphism of ordered division algebras.

\smallskip

Consider any $t:\R$.

\ind By theorem~0.9(i) choose $s:\R$ such that $0,t < s$.

\ind Since $F^*:VR\to\R^+$ is surjective choose vector ratios $A,B$ such that
$F^*(A) = s$ and $F^*(B) = s-t$.

\ind Then $F^\dagger(A,B) = F^*(A) - F^*(B) = t$.

\ind Thus $\exists x:DVR\ F^\dagger(x) = t$.

This shows that $\forall t:\R\ \exists x:DVR\ F^\dagger(x) = t$, i.e.,
$F^\dagger$ is surjective.

Thus $F^\dagger$ is an isomorphism of ordered division algebras. \qed }

\bigbreak\f
Thus we have seen two kinds of reciprocity between Euclidean incidence-order
geometries and ordered division algebras:

\blob from a geometry $\G$ construct the directed vector ratios $\DVR$, and
from there construct the triple model $\IOG(\DVR)$; the two geometries are
isomorphic (this will be shown in theorem~7.23);

\blob from an algebra $\Cal R$ construct the triple model $\IOG(\Cal R)$, and
from there construct the directed vector ratios $\DVR$; the two algebras are
isomorphic (theorem~3.77).

\newpage

\ifx\globalsisloaded\relax\else
\let\globalsisloaded=\relax\fi

\def\runninghead{\S4: Incidence-order-congruence geometries}

\head{Chapter 4: Incidence-Order-Congruence Geometries}

\bigbreak\f
\S4.1. Incidence-order-congruence geometries

\f
\S4.2. Order and congruence of angles

\f
\S4.3. Acute, obtuse and right angles

\f
\S4.4. Midpoints, perpendiculars, mediators and orthogonal projections

\f
\S4.5. Orthogonal and orthonormal coordinate frames

\f
\S4.6. Reflection of a point in a plane

\f
\S4.7. Transporting a point from one line to another

\f
\S4.8. Transporting a point from one plane to another

\f
\S4.9. Transporting a point in three-dimensional space

\f
\S4.10. The sum of line segments

\f
\S4.11. The sum of angles

\f
\S4.12. Points lying on a circle

\f
\S4.13. The ordered abelian group $\Cal P_{0,1}(l)$ on the points of a line

\f
\S4.14. Cells and polygons

\f
\S4.15. The congruence topology

\f
\S4.16. Triple models

\subhead{4.1. Incidence-order-congruence geometries}
In this chapter we introduce a congruence relation, $\seg ab \cong \seg cd$,
meaning that line segments $\seg ab$ and $\seg cd$ are of the same length.
Naturally we define this (negative) relation in terms of a (positive) order
relation, $\seg ab \shorter \seg cd$, meaning that $\seg ab$ is shorter than
$\seg cd$. This allows us to set up the usual apparatus of metric geometry:
order of angles, theorems on the sides and angles of triangles, right angles,
perpendicular projections, rigid transport of points, and sums of line segments
and angles.

We shall \i{not} assume the Euclidean axioms until the next chapter. Hence there
are no vectors in this chapter. We construct a theory of orthonormal coordinate
frames, independent of the Euclidean theory of affine coordinate frames in the
previous chapter. In place of the algebra of directed vector ratios, which were
used as coordinates in the previous chapter, the best we can do is to define an
ordered abelian group structure $\Cal P_{0,1}(l)$ on the points of a line.

The theory of cells and polygons, begun in incidence-order geometry (chapter~2),
is extended with a theory of area; in this chapter we can only compare areas,
not measure them.

\defn An \i{incidence-order-congruence geometry} is a sextuple $\iocgeom{}$,
where $\iogeom{}$ is an incidence-order geometry and $\shorter$ is a binary
relation on line segments, satisfying the following axioms.

\item{4.1} $\shorter$ is a linear order on line segments and respects apartness

\item{4.2} $\forall^\#a,b\ \forall^\# a',c'\ \exists b'\ (\B(c',a',b') \and
\C ab)$

\item{4.3} $\forall a\ \forall^\# b,c,d\ (\seg ad \incong \seg ab;\seg ac
\OR d \out bc)$

\item{4.4} $\forall a,b,c,a',b',c'\ (\l bc \imp b \out \seg ac \OR \l ac \OR
\s ab)$

\item{4.5} $\forall^\text{cl}a,b,c\ \forall^\text{cl}a',b',d'\ (\C ab \imp
\exists e',c'\ (e' \in a'b' \and \B(d',e',c') \and \C ac \and \C bc))$

\item{4.6} $\forall^\# a,b\ \forall^\# c,d,e\ (\seg ae \incong \seg ac;\seg
ad \OR \seg be \incong \seg bc;\seg bd \OR a,c,d,e\text{ contraplanar} \OR
\newline b,c,d,e\text{ contraplanar})$

\item{4.7} $\forall a,b,c,d,a',b',c',d'\ (\B(a,b,c) \and \B(a',b',c') \and
\s ad \imp \I ab \OR \newline \I bc \OR \s bd \OR \l cd)$

\medskip\f
where the relations $\longer,\shortereq,\longereq,\incong,\cong$ are defined by
$$\forall a,b,c,d\ \left\lbrace\eqalign{
\seg ab \longer \seg cd &\iff \seg cd \shorter \seg ab \cr
\seg ab \incong \seg cd &\iff \seg ab \shorter \seg cd \OR \seg ab \longer
\seg cd
}\qquad\eqalign{
\seg ab \shortereq \seg cd &\iff \seg cd \longereq \seg ab
\iff \NOT\, \seg ab \longer \seg cd \cr
\seg ab \cong \seg cd &\iff \seg ab \shortereq \seg cd \and \seg ab \longereq
\seg cd.
}\right.$$

\medbreak\f
These axioms are a constructive reformulation of Hilbert's axioms of congruence.
We take the (positive) length order relation $\shorter$ as primitive, rather
than the (negative) congruence relation $\cong$. Axiom~4.1 corresponds to
Hilbert's axiom~IV,2, which states that congruence is symmetric and transitive.
Axioms~4.2 and 4.3 correspond to Hilbert's axiom~IV,1. Axiom~4.3 is the
uniqueness part: it states that no more than two points lie at a certain
distance from the point $a$ on a certain line; i.e., given three separate points
$b,c,d$ they must differ in their distances from $a$ or be contralinear.

Axiom~4.4 is a positive form of Hilbert's axiom~IV,3; see theorem~4.7(iii) below
for how the latter is derived from the former.

Hilbert's remaining axioms use the concept of congruence of angles. I prefer to
state all axioms in terms of order and congruence of line segments. Allowing for
this difference, axioms~4.5 and 4.6 correspond to Hilbert's axiom~IV,4.
Axiom~4.5 asserts the existence of a point $c'$ on a specified plane $a'b'd'$ on
a specified side of the line $a'b'$ (the side opposite to $d'$) at specified
distances from $a'$ and $b'$. Axiom~4.6 is the uniqueness part of this: it
states that there are no more than two points on a plane at specified distances
from $a$ and $b$; i.e., given three separate points $c,d,e$ they must differ in
their distances from $a$ or $b$, or not all be on one plane with $a,b$.

Because of my different approach to angle congruence, Hilbert's axioms~IV,5
(symmetry and transitivity of angle congruence) and IV,6 (the side-angle-side
property) are provable: see theorem~4.18(iii) and theorem~4.25 below. However, I
do need another axiom, 4.7, to tie angle order to line-segment order; see
theorem~4.10 for its consequences. It ensures that angle order is well-defined:
see \S4.2 below.

\medbreak
In this chapter (until we consider triple models in \S4.16), consider an
arbitrary incidence-order-congruence geometry $\iocgeom{}$. All the theorems of
chapters~1 and 2 (but not 3) still apply.

\theorem 4.1. All four forms of the closest-point hypothesis hold (see \S1.7).

\indentedlayout{

\proof

Recall that, by theorem~1.21, the linear form of the strong closest-point
hypothesis, lsCPH, implies the other three forms, so it suffices to prove this.

Consider any line $l$ and any point $a$.

\ind By theorem~1.4(i) choose a point $c\from l$ such that $c \apart a$,

\ind and choose a point $d\from l$ such that $d \apart c$.

\ind By axiom~4.2 choose a point $b_1$ such that $\B(d,c,b_1)$ and $\seg ca
\cong \seg c{b_1}$.

\ind Then $b_1 \in cd = l$ and $b_1 \apart c$,

\ind so by axiom~4.2 choose a point $b_2$ such that $\B(b_1,c,b_2)$ and $\seg
ca \cong \seg c{b_2}$.

\ind Then $b_2 \in b_1c = l$ and $b_1 \apart b_2$,

\ind so $b_1 \apart a \OR a \apart b_2$.~(1)

\ind Suppose $b_1 \apart a$.

\iind Suppose $a \apart b_2$.

\iiind Then $\apart\!(a,b_1,b_2)$,

\iiind so by axiom~4.3 $\seg ca \incong \seg c{b_1};\seg c{b_2} \OR a \out
b_1b_2$,

\iiind i.e., $a \out l$.

\iind This shows that $a \apart b_2 \imp a \out l$,

\iind so, taking $b$ as $b_2$, $\exists b\from l\ (a \apart b \imp a \out
l)$.

\ind This shows that $b_1 \apart a \imp \exists b\from l\ (a \apart b \imp a
\out l)$.~(2)

\ind Similarly, swapping $b_1$ and $b_2$, we show
$a \apart b_2 \imp \exists b\from l\ (a \apart b \imp a \out l)$.~(3)

\ind By (1), (2) and (3), $\exists b\from l\ (a \apart b \imp a \out l)$.

This shows that $\forall l\ \forall a\ \exists b\from l\ (a \apart b \imp a \out
l)$, which is lsCPH.

The other three forms of the closest-point hypothesis then follow. \qed }

\theorem 4.2.

\item{(i)} $\incong$ is a distinction relation, and $\cong$ is its negation

\item{(ii)} $\forall a,a',b\ (\seg ab \incong \seg{a'}b \imp a \apart a')$

\item{(iii)} $\forall a,a',b,c,d\ (\seg ab \shorter \seg cd \imp a \apart a' \OR
\seg{a'}b \shorter \seg cd)$

\item{(iv)} $\forall a,b,c,c',d\ (\seg ab \shorter \seg cd \imp c \apart c'
\OR \seg ab \shorter \seg{c'}d)$

\indentedlayout{

\proof

(i)

There are three conditions to verify for a distinction relation.

\smallbreak

\under{(a) $\forall a,b,c,d\ (\seg ab \incong \seg cd \imp \seg ab \apart \seg
cd)$}

Consider any points $a,b,c,d$ such that $\seg ab \incong \seg cd$.

\ind Then $\seg ab \shorter \seg cd \OR \seg cd \shorter \seg ab$.

\ind Since $\shorter$ respects apartness, $\seg ab \shorter \seg cd \imp \seg
ab \shorter \seg ab \OR \seg ab \apart \seg cd$.

\ind But since $\NOT\, \seg
ab \shorter \seg ab$ this simplifies to $\seg ab \shorter \seg cd \imp \seg ab
\apart \seg cd$.

\ind Similarly $\seg cd \shorter \seg ab \imp
\seg cd \apart \seg ab$.

\ind So in either case $\seg ab \apart \seg cd$.

This shows that $\forall a,b,c,d\ (\seg ab \incong \seg cd \imp \seg ab \apart
\seg cd)$.

\smallbreak

\under{(b) $\forall a,b,c,d\ (\seg ab \incong \seg cd \imp \seg cd
\incong \seg ab)$} is immediate.

\smallbreak

\under{(c) $\forall a,b,c,d,e,f\ (\seg ab \incong \seg ef \imp \seg ab \incong
\seg cd \OR \seg cd \incong \seg ef)$} is immediate.

\smallbreak

It is immediate that $\forall a,b,c,d\ (\NOT\, \seg ab \incong \seg cd \iff \seg
ab \cong \seg cd)$.

\medbreak

(ii)

Consider any points $a,a',b$ such that $\seg ab \incong \seg{a'}b$.

\ind Then by part~(i) $\seg ab \apart \seg{a'}b$,

\ind so, by definition of $\apart$ for line segments, $a \apart a'$.

This shows that $\forall a,a',b\ (\seg ab \incong \seg{a'}b \imp a \apart a')$.

\medbreak

(iii)

Consider any points $a,a',b,c,d$ such that $\seg ab \shorter \seg cd$.

\ind By axiom~4.1 $\seg ab \shorter \seg{a'}b \OR \seg{a'}b \shorter \seg cd$,

\ind so by part~(ii) $a \apart a' \OR \seg{a'}b \shorter \seg cd$.

This shows that $\forall a,a',b,c,d\ (\seg ab \shorter \seg cd \imp a \apart a'
\OR \seg{a'}b \shorter \seg cd)$.

\medbreak

(iv)

Consider any points $a,b,c,c',d$ such that $\seg ab \shorter \seg cd$.

\ind By axiom~4.1 $\seg ab \shorter \seg{c'}d \OR \seg{c'}d \shorter \seg cd$,

\ind so by part~(ii) $\seg ab \shorter \seg{c'}d \OR c' \apart c$,

\ind i.e., $c \apart c' \OR \seg ab \shorter \seg{c'}d$.

This shows that $\forall a,b,c,c',d\ (\seg ab \shorter \seg cd \imp c \apart c'
\OR \seg ab \shorter \seg{c'}d)$. \qed }

\theorem 4.3.

\item{(i)} $\forall l\ \forall a,b,c\from l\ (b \apart c \imp \seg ab \incong
\seg ac \OR \B(b,a,c))$

\item{(ii)} $\forall a,b,c\ (\B(a,b,c) \imp \seg ab \shorter \seg ac)$

\item{(iii)} $\forall a,b,c\ (b \sim_a c \imp (b \apart c \iff \seg ab \incong
\seg ac))$

\item{(iv)} $\forall^\# a,b\ \forall^\# a',b'\ \exists! b^*\ (b^* \sim_a b \and
\seg a{b^*} \cong \seg{a'}{b'})$

\item{(v)} $\forall a,b,c\ (b \sim_a c \and \seg ab \shorter \seg ac \imp
\B(a,b,c))$

\indentedlayout{

\proof

(i)

Consider any line $l$ and any points $a,b,c\from l$ such that $b \apart c$.

\ind Then $b \apart a \OR a \apart c$. (1)

\ind Suppose $b \apart a$.

\iind By axiom~4.2 choose a point $b'$ such that $\B(b,a,b')$ and $\seg ab
\cong \seg a{b'}$.

\iind Then $b' \in l$ and $\apart\!(b,a,b')$.

\iind Choose a point $d$ such that $\B(a,b',d)$.

\iind By theorem~2.1(vi), $\B(b,a,c) \OR \B(c,b',d)$. (2)

\iind Suppose $\B(c,b',d)$.

\iiind Then $\apart\!(b,b',c)$,

\iiind so by axiom~4.3 $\seg ac \incong \seg ab;\seg a{b'} \OR c \out bb'$.

\iiind But, since $c \in l=bb'$ and $\seg ab
\cong \seg a{b'}$, this gives $\seg ab \incong \seg ac$.

\iind This shows that $\B(c,b',d) \imp \seg ab \incong \seg ac$. (3)

\iind By (2) and (3), $\seg ab \incong \seg ac \OR \B(b,a,c)$.

\ind This shows that $b \apart a \imp \seg ab \incong \seg ac \OR \B(b,a,c)$.
(4)

\ind Similarly (swapping $b$ and $c$), $a \apart c \imp \seg ab \incong \seg ac
\OR \B(b,a,c)$. (5)

\ind By (1), (4) and (5), $\seg ab \incong \seg ac \OR \B(b,a,c)$.

This shows that $\forall l\ \forall a,b,c\from l\ (b \apart c \imp \seg ab
\incong \seg ac \OR \B(b,a,c))$.

\medbreak

(ii)

Consider any points $a,b,c$ such that $\B(a,b,c)$.

\ind By axiom~2.2 choose a line $l$ such that $a,b,c \in l$.

\ind Since $b \apart c$, part~(i) gives $\seg ab \incong \seg ac \OR
\B(b,a,c)$,

\ind but from $\B(a,b,c)$ we have $\NOT \B(b,a,c)$,

\ind so $\seg ab \incong \seg ac$.~(1)

\ind An instance of axiom~4.4 is $\seg ba \longer \seg ca \imp b \out \seg ca
\OR \seg ca \longer \seg ba \OR \seg cb \shorter \seg bc$,

\ind but we have $b \in \seg ca$,

\ind and by axiom~4.1 $\seg ba \longer \seg ca \imp \NOT\,\seg ca \longer \seg
ba$

\ind and $\NOT\,\seg cb \shorter \seg bc$,

\ind so in fact $\NOT\,\seg ba \longer \seg ca$.~(2)

\ind By (1) and (2), $\seg ab \shorter \seg ac$.

This shows that $\forall a,b,c\ (\B(a,b,c) \imp \seg ab \shorter \seg ac)$.

\medbreak

(iii)

Consider any points $a,b,c$ such that $b \sim_a c$.

\ind Suppose $b \apart c$.

\iind Choose a line $l$ such that $a \in l$ and $b \sim_{al} c$.

\iind Now, $a \apart b,c$,

\iind so by axiom~4.2 choose a point $d$ such that $\B(c,a,d)$ and $\seg ad
\cong \seg ab$.

\iind Then $d \in l$,

\iind and $b \sim_{al} c \simapart_{al} d$,

\iind so $\apart\!(b,c,d)$,

\iind so by axiom~4.3 $\seg ab \incong \seg ac;\seg ad \OR b \out cd$,

\iind but $b \in l=cd$,

\iind so in fact $\seg ab \incong \seg ac$.

\ind This shows that $b \apart c \imp \seg ab \incong \seg ac$.

\ind Conversely suppose $\seg ab \incong \seg ac$.

\iind By theorem~4.2(i) this implies $\seg ab \apart \seg ac$,

\iind so by the definition of apartness for line segments $b \apart c$.

\ind This shows that $\seg ab \incong \seg ac \imp b \apart c$.

This shows that $\forall a,b,c\ (b \sim_a c \imp (b \apart c \iff \seg ab
\incong \seg ac))$.

\medbreak

(iv)

Consider any points $a,b,a',b'$ such that $a \apart b$ and $a' \apart b'$.

\ind Choose a point $b^\dagger$ such that $\B(b^\dagger,a,b)$.

\ind By axiom~4.2 choose a point $b^*$ such that $\B(b^\dagger,a,b^*)$ and
$\seg a{b^*} \cong \seg{a'}{b'}$.

\ind Then $b^* \sim_a b$.

\ind Thus $\exists b^*\ (b^* \sim_a b \and \seg a{b^*} \cong \seg{a'}{b'})$.

\ind Consider any points $b^*_1,b^*_2$ such that $b^*_1,b^*_2 \sim_a b$ and
$\seg a{b^*_1}, \seg a{b^*_2} \cong \seg{a'}{b'}$.

\iind Then $\seg a{b^*_1} \cong \seg a{b^*_2}$.

\iind Contraposing part~(iii) gives $b^*_1=b^*_2$.

\ind This shows that $\exists^{\le1} b^*\ (b^* \sim_a b \and
\seg a{b^*} \cong \seg{a'}{b'})$.

\ind Thus $\exists! b^*\ (b^* \sim_a b \and \seg a{b^*} \cong \seg{a'}{b'})$.

This shows that $\forall^\# a,b\ \forall^\# a',b'\ \exists! b^*\ (b^* \sim_a b
\and \seg a{b^*} \cong \seg{a'}{b'})$.

\medbreak

(v)

Consider any points $a,b,c$ such that $b \sim_a c$ and $\seg ab \shorter \seg
ac$.

\ind Choose a line $l$ such that $a \in l$ and $b \sim_{al} c$.

\ind Then $b,c \in l$ and $b,c \apart a$.

\ind Also, by theorem~4.2(ii), $b \apart c$.

\ind Thus $\apart\!(a,b,c)$,

\ind so by axiom~2.6 $\B(a,b,c) \OR \B(b,c,a) \OR \B(c,a,b)$.

\ind But since $b \sim_{al} c$ we can rule out $\B(c,a,b)$.

\ind Suppose $\B(b,c,a)$.

\iind Part~(ii) gives $\seg ac \shorter \seg ab$,

\iind contrary to the hypothesis $\seg ab \shorter \seg ac$.

\ind This rules out $\B(b,c,a)$.

\ind Hence the only remaining case is $\B(a,b,c)$.

This shows that $\forall a,b,c\ (b \sim_a c \and \seg ab \shorter \seg ac \imp
\B(a,b,c))$. \qed }

\defn A line segment $\seg ab$ is \i{positive} iff $a \apart b$.

\theorem 4.4. (Positive line segments)

\item{(i)} $\forall a,b,c,d\ (\seg ab \shorter \seg cd \imp c \apart d)$

\item{(ii)} $\forall a,b,c\ \seg aa \shortereq \seg bc$

\item{(iii)} $\forall a,b\ \seg aa \cong \seg bb$

\item{(iv)} $\forall a,c,d\ (\seg aa \shorter \seg cd \iff c \apart d)$

\item{(v)} $\forall a,b,c,d\ (a \apart b \imp c \apart d \OR \seg cd \shorter
\seg ab)$

\indentedlayout{

\proof

(i)

Consider any points $a,b,c,d$.

\ind Choose a point $e$ such that $e \apart a$.

\ind Choose a point $f$ such that $f \apart c$.

\ind By axiom~4.2 choose a point $g$ such that $\B(e,a,g)$ and $\seg cf \cong
\seg ag$.

\ind Two instances of axiom~4.4 are $\seg cd \longer \seg ab \imp c \out \seg
fd \OR \seg fd \longer \seg gb \OR \seg fc \shorter \seg ga$

\ind and $\seg cd \longer \seg ab \imp d \out \seg fc \OR \seg fc \longer \seg
ga \OR \seg fd \shorter \seg gb$.

\ind By theorem~2.40(iv) $c \out \seg fd \imp c \apart d$ and $d \out \seg fc
\imp c \apart d$.

\ind Also, $\seg fd \longer \seg gb \imp \NOT\,\seg fd \shorter \seg gb$.

\ind We can rule out $\seg fc \shorter \seg ga$ and $\seg fc \longer \seg ga$.

\ind Consequently $\seg ab \shorter \seg cd \imp c \apart d$.

This shows that $\forall a,b,c,d\ (\seg ab \shorter \seg cd \imp c \apart d) $.

\medbreak

(ii)

Consider any points $a,b,c$.

\ind Suppose $\seg bc \shorter \seg aa$.

\iind Then by part~(i) $a \apart a$,

\iind which is impossible.

\ind This shows that $\seg aa \shortereq \seg bc$.

This shows that $\forall a,b,c\ \seg aa \shortereq \seg bc$.

\medbreak

(iii)

Consider any points $a,b$.

\ind By part~(ii) $\seg aa \shortereq \seg bb$ and $\seg bb \shortereq \seg
aa$,

\ind so $\seg aa \cong \seg bb$.

This shows that $\forall a,b\ \seg aa \cong \seg bb$.

\medbreak

(iv)

Consider any points $a,c,d$.

\ind By part~(i) $\seg aa \shorter \seg cd \imp c \apart d$.

\ind Conversely, suppose $c \apart d$.

\iind Choose a line $l \equiv cd$.

\iind By theorem~4.3(i) $\seg cc \incong \seg cd \OR \B(c,c,d)$,

\iind so in fact $\seg cc \incong \seg cd$,

\iind but by part~(ii) $\seg cc \shortereq \seg cd$,

\iind so $\seg cc \shorter \seg cd$,

\iind so, by part~(iii) and axiom~4.1, $\seg aa \shorter \seg cd$,

\ind This shows that $c \apart d \imp \seg aa \shorter \seg cd$.

This shows that $\forall a,c,d\ (\seg aa \shorter \seg cd \iff c \apart d)$.

\medbreak

(v)

Consider any points $a,b,c,d$ such that $a \apart b$.

\ind By part~(iv) $\seg cc \shorter \seg ab$,

\ind so $\seg cc \shorter \seg cd \OR \seg cd \shorter \seg ab$,

\ind and so by part~(i) $c \apart d \OR \seg cd \shorter \seg ab$.

This shows that $\forall a,b,c,d\ (a \apart b \imp c \apart d \OR \seg cd
\shorter \seg ab)$. \qed }

\theorem 4.5. (Subtraction of line segments)

\item{(i)} $\forall l,m\ \forall a,b,c\from l\ \forall a',b',c'\from m\ (\I
bc \imp \B(b,a,c) \OR \B(b',a',c') \OR \I ab \OR \I ac)$

\item{(ii)} $\forall a,b,c,a',b',c'\ (b \sim_a c \and b' \sim_{a'} c' \and
\C ab \and \C ac \imp \C bc)$

\indentedlayout{

\proof

(i)

Consider any lines $l,m$ and any points $a,b,c\from l$ and $a',b',c'\from m$
such that $\I bc$.

\ind Then $\seg{b'}{c'} \shorter \seg bc \OR \s bc$.~(1)

\ind Suppose $\seg{b'}{c'} \shorter \seg bc$.

\iind By axiom~4.4 $b \out \seg ac \OR \l ac \OR \s ab$,~(2)

\iind and likewise $c \out \seg ab \OR \l ab \OR \s ac$.~(3)

\iind Suppose $b \out \seg ac$ and $c \out \seg ab$.

\iiind Then $\apart\!(b,a,c)$,

\iiind so by axiom~2.6 $\B(b,a,c) \OR \B(c,b,a) \OR \B(a,c,b)$.

\iiind But from $b \out \seg ac$ theorem~2.40(ii) gives $\NOT\B(c,b,a)$

\iiind and from $c \out \seg ab$ theorem~2.40(ii) gives $\NOT\B(a,c,b)$,

\iiind so in fact $\B(b,a,c)$.

\iind This shows that $b \out \seg ac \and c \out \seg ab \imp \B(b,a,c)$.~(4)

\iind By (2), (3) and (4), $\B(b,a,c) \OR \I ab \OR \I ac$.

\ind This shows that $\seg{b'}{c'} \shorter \seg bc \imp \B(b,a,c) \OR \I ab
\OR \I ac$.~(5)

\ind Similarly, $\s bc \imp \B(b',a',c') \OR
\seg{a'}{b'} \incong \seg ab \OR \seg{a'}{c'} \incong \seg ac$.~(6)

\ind By (1), (5) and (6), $\B(b,a,c) \OR \B(b',a',c') \OR \I ab \OR \I ac$.

This shows that $\forall l,m\ \forall a,b,c\from l\ \forall a',b',c'\from m\ (\I
bc \imp \B(b,a,c) \OR \B(b',a',c') \OR \I ab \OR \I ac)$.

\medbreak

(ii)

Consider any points $a,b,c,a',b',c'$ such that $b \sim_a c$ and $b' \sim_{a'}
c'$ and $\C ab$ and $\C ac$.

\ind Choose a line $l$ such that $b \sim_{al} c$ and a line $m$ such that $b'
\sim_{a'm} c'$.

\ind Then $a,b,c \in l$ and $a',b',c' \in m$ and $\NOT\B(b,a,c)$ and
$\NOT\B(b',a',c')$,

\ind so by the contrapositive of part~(i) $\C bc$.

This shows that $\forall a,b,c,a',b',c'\ (b \sim_a c \and b' \sim_{a'} c' \and
\C ab \and \C ac \imp \C bc)$. \qed }

\theorem 4.6. (Relation between $\B$ and $\shorter$)

\item{(i)} $\forall a,b,c,d\ (a \apart b \and \seg ab \shorter \seg cd \iff
\exists e\ (\B(c,e,d) \and \seg ab \cong \seg ce))$

\item{(ii)} $\forall a,b,e,f\ (\seg ab \shorter \seg ef \imp \exists c,d\
(\seg ab \shorter \seg cd \and \seg cd \shorter \seg ef))$

\item{(iii)} $\forall^\# a,b\ \forall^\# a',c'\ \exists!b'\ (\B(c',a',b') \and
\C ab)$

\item{(iv)} $\forall l,m\ \forall a,b\from l\ \forall a'\from m\ \exists b'\from
m\ \C ab$

\item{(v)} $\forall a\ \forall b,c\apart a\ (b \apart c \iff \seg ab \incong
\seg ac \OR \halfline ab \apart \halfline ac)$

\item{(vi)} $\forall l\ \forall a,b,c\from l\ (\B(a,b,c) \iff \seg ab,\seg bc
\shorter \seg ac)$

\item{(vii)} $\forall l\ \forall a,b,c\from l\ (a \sim_b c \iff \seg ac
\shorter \seg ab;\seg bc)$

\item{(viii)} $\forall a,b,c,d\ (\B(a,c,b) \and \B(a,d,b) \imp \seg cd
\shorter \seg ab)$

\medskip\f
(Recall the halfline notation $\halfline ab$ from \S2.8.)

\indentedlayout{

\proof

(i)

Consider any points $a,b,c,d$.

\ind Suppose $a \apart b$ and $\seg ab \shorter \seg cd$.

\iind By theorem~4.4(i) $c \apart d$,

\iind so choose a point $d^*$ such that $\B(d^*,c,d)$.

\iind By axiom~4.2 choose a point $e$ such that $\B(d^*,c,e)$ and $\seg ab
\cong \seg ce$.

\iind Then $d \sim_c e$ and by axiom~4.1 $\seg ce \shorter \seg cd$,

\iind so by theorem~4.3(v) $\B(c,e,d)$.

\iind Thus $\exists e\ (\B(c,e,d) \and \seg ab \cong \seg ce)$.

\ind This shows that $a \apart b \and \seg ab \shorter \seg cd \imp \exists e\
(\B(c,e,d) \and \seg ab \cong \seg ce)$.

\ind Suppose $\exists e\ (\B(c,e,d) \and \seg ab \cong \seg ce)$.

\iind Choose such a point $e$.

\iind By theorem~4.3(ii) $\seg ce \shorter \seg cd$,

\iind so by axiom~4.1 $\seg ab \shorter \seg cd$.

\iind Also, $c \apart e$, so by theorem~4.4(v) $a \apart b$.

\ind This shows that $\exists e\ (\B(c,e,d) \and \seg ab \cong \seg ce) \imp a
\apart b \and \seg ab \shorter \seg cd$.

This shows that $\forall a,b,c,d\ (a \apart b \and \seg ab \shorter \seg cd \iff
\exists e\ (\B(c,e,d) \and \seg ab \cong \seg ce))$.

\medbreak

(ii)

Consider any points $a,b,e,f$ such that $\seg ab \shorter \seg ef$.

\ind By theorem~4.4(i) $e \apart f$,

\ind so choose a point $g$ such that $\B(e,g,f)$.

\ind Since $e \apart g$ theorem~4.4(v) gives $a \apart b \OR \seg ab \shorter
\seg eg$,

\ind Suppose $a \apart b$,

\iind so by part~(i) choose a point $h$ such that $\B(e,h,f)$ and $\seg ab
\cong \seg eh$.

\iind Choose a point $d$ such that $\B(h,d,f)$.

\iind Then $\B_4(e,h,d,f)$, so $\B(e,h,d)$ and $\B(e,d,f)$,

\iind so by theorem~4.3(ii) $\seg eh \shorter \seg ed$ and $\seg ed \shorter
\seg ef$,

\iind so $\seg ab \shorter \seg ed$.

\iind Thus, taking $c$ as $e$, we have $\exists c,d\ (\seg ab \shorter \seg cd
\and \seg cd \shorter \seg ef)$.

\ind This shows that $a \apart b \imp \exists c,d\ (\seg ab \shorter \seg cd
\and \seg cd \shorter \seg ef)$.

\ind Suppose $\seg ab \shorter \seg eg$.

\iind By theorem~4.3(ii) $\seg eg \shorter \seg ef$,

\iind so, taking $c$ as $e$ and $d$ as $g$, we have $\exists c,d\ (\seg ab
\shorter \seg cd \and \seg cd \shorter \seg ef)$.

\ind This shows that $\seg ab \shorter \seg eg \imp \exists c,d\ (\seg ab
\shorter \seg cd \and \seg cd \shorter \seg ef)$.

\ind Thus in both cases $\exists c,d\ (\seg ab \shorter \seg cd \and \seg cd
\shorter \seg ef)$.

This shows that $\forall a,b,e,f\ (\seg ab \shorter \seg ef \imp \exists c,d\
(\seg ab \shorter \seg cd \and \seg cd \shorter \seg ef))$.

\medbreak

(iii)

Consider any points $a,b,a',c'$ such that $a \apart b$ and $a' \apart c'$.

\ind By axiom~4.2 choose a point $b'$ such that $\B(c',a',b') \and
\C ab$.

\ind Consider any point $b''$.

\iind Suppose $b'=b''$.

\iiind Then, since $\B$ respects equality, $\B(c',a',b'')$,

\iiind and $\C ab = \seg{a'}{b''}$, so $\seg ab \cong
\seg{a'}{b''}$.

\iind This shows that $b'=b'' \imp \B(c',a',b'') \and \seg ab \cong
\seg{a'}{b''}$.

\iind Conversely, suppose $\B(c',a',b'')$ and $\seg ab \cong \seg{a'}{b''}$.

\iiind Then $b' \sim_{a'} b''$ and $\seg{a'}{b'} \cong \seg{a'}{b''}$,

\iiind so by the contrapositive of theorem~4.3(iii) $b'=b''$.

\iind This shows that $\B(c',a',b'') \and \seg ab \cong \seg{a'}{b''} \imp
b'=b''$.

\ind This shows that $\forall b''\ (b'=b'' \iff \B(c',a',b'') \and \seg ab
\cong \seg{a'}{b''})$.

\ind so $\exists!b'\ (\B(c',a',b') \and \C ab)$.

This shows that $\forall^\# a,b\ \forall^\# a',c'\ \exists!b'\ (\B(c',a',b')
\and \C ab)$.

\medbreak

(iv)

Consider any lines $l,m$, any points $a,b\from l$, and any point $a'\from m$.

\ind By theorem~2.22(ii) choose a point $c\from l$ such that $a \sim_{cl} b$.

\ind Choose a point $d'\from m$ such that $d' \apart a'$.

\ind By axiom~4.2 choose a point $c'$ such that $\B(d',a',c')$ and $\seg ac
\cong \seg{a'}{c'}$.

\ind Choose a point $e'$ such that $\B(a',c',e')$.

\ind Note that $c',e' \in m$.

\ind Since $b \apart c$ and $e' \apart c'$, by axiom~4.2 choose a point
$b'$ such that $\B(e',c',b')$ and $\C cb$.

\ind Then $b' \in m$.

\ind Since $a \sim_{cl} b$ we have $\NOT \B(a,c,b)$,

\ind and since $\B(a',c',e')$ and $\B(e',c',b')$ theorem~2.1(ix) gives
$\NOT\B(a',c',b')$.

\ind An instance of theorem~4.5(i) is $\I ab \imp \B(a,c,b) \OR \B(a',c',b')
\OR \I ca \OR \I cb$,

\ind so $\C ab$.

\ind Thus $\exists b'\from m\ \C ab$.

This shows that $\forall l,m\ \forall a,b\from l\ \forall a'\from m\ \exists
b'\from m\ \C ab$.

\medbreak

(v)

Consider any points $a,b,c$ such that $b,c \apart a$.

\ind Suppose $b \apart c$.

\iind By axiom~4.2 choose a point $b^*$ such that $\B(b^*,a,b)$ and $\seg ab
\cong \seg a{b^*}$.

\iind By theorem~2.9(i) choose a plane $P$ such that $a \in P$ and $b,b^* \out
P$.

\iind Then $b \simapart_P b^*$,

\iind so by theorem~2.15(i) $b \simapart_P c \OR c \apart b^*$.~(1)

\iind Theorem~2.61(xii) gives $b \simapart_P c \imp c \out \halfline ab$.~(2)

\iind Suppose $c \apart b^*$.

\iiind Thus $\apart\!(b,b^*,c)$,

\iiind so by axiom~4.3 $\seg ac \incong \seg ab;\seg a{b^*} \OR c \out bb^*$,

\iiind hence by theorem~2.61(viii) $\seg ab \incong \seg ac \OR c \out
\halfline ab$.

\iind This shows that $c \apart b^* \imp \seg ab \incong \seg ac \OR c \out
\halfline ab$.~(3)

\iind By (1), (2) and (3), $\seg ab \incong \seg ac \OR c \out \halfline ab$,

\iind so $\seg ab \incong \seg ac \OR \halfline ab \apart \halfline ac$.

\ind This shows that $b \apart c \imp \seg ab \incong \seg ac \OR \halfline ab
\apart \halfline ac$.

\ind Conversely, theorem~4.2(ii) gives $\seg ab \incong \seg ac \imp b \apart
c$,

\ind whereas theorem 2.61(v) gives $\halfline ab \apart \halfline ac \imp b
\apart c$.

\ind Thus $b \apart c \iff \seg ab \incong \seg ac \OR \halfline ab \apart
\halfline ac$.

This shows that $\forall a\ \forall b,c\apart a\ (b \apart c \iff \seg ab
\incong \seg ac \OR \halfline ab \apart \halfline ac)$.

\medbreak

(vi)

Consider any line $l$ and any points $a,b,c\from l$.

\ind By theorem~4.3(ii) $\B(a,b,c) \imp \seg ab,\seg bc \shorter \seg ac$.

\ind Conversely, suppose $\seg ab,\seg bc \shorter \seg ac$.

\iind By theorem~4.4(i) $a \apart c$.

\iind By theorem~4.2(ii) $b \apart c$ and $b \apart a$.

\iind So by axiom~2.6 $\B(a,b,c) \OR \B(b,c,a) \OR \B(c,a,b)$.

\iind By theorem~4.3(ii) $\B(b,c,a)$ would imply $\seg ca \shorter \seg ba$ and
$\B(c,a,b)$ would imply $\seg ca \shorter \seg cb$ -- both contrary to
hypothesis.

\iind Thus in fact $\B(a,b,c)$.

\ind This shows that $\seg ab,\seg bc \shorter \seg ac \imp \B(a,b,c)$.

\ind Thus $\B(a,b,c) \iff \seg ab,\seg bc \shorter \seg ac$.

This shows that $\forall l\ \forall a,b,c\from l\ (\B(a,b,c) \iff \seg ab,\seg
bc \shorter \seg ac)$.

\medskip

(vii)

Consider any line $l$ and any points $a,b,c\from l$.

\ind Suppose $a \sim_b c$.

\iind Then $a,c \apart b$,

\iind so by theorem~4.4(v) $a \apart c \OR \seg ac \shorter \seg ab$.

\iind Suppose $a \apart c$.

\iiind Then $\apart\!(a,b,c)$,

\iiind so by axiom~2.6 $\B(a,b,c) \OR \B(a,c,b) \OR \B(c,a,b)$.

\iiind Since $a \sim_b c$ we can exclude $\B(a,b,c)$.

\iiind By theorem~4.3(ii) $\B(a,c,b) \imp \seg ac \shorter \seg ab$
and $\B(c,a,b) \imp \seg ac \shorter \seg bc$.

\iiind Thus $\seg ac \shorter \seg ab;\seg bc$.

\iind This shows that $a \apart c \imp \seg ac \shorter \seg ab;\seg bc$.

\iind Thus in any case $\seg ac \shorter \seg ab;\seg bc$.

\ind This shows that $a \sim_b c \imp \seg ac \shorter \seg ab;\seg bc$.

\ind Suppose $\seg ac \shorter \seg ab$.

\iind By theorem~4.4(i) $a \apart b$.

\iind By theorem~4.2(ii) $c \apart b$.

\iind So $a \sim_{bl} c \OR a \simapart_{bl} c$,

\iind i.e., $a \sim_b c \OR \B(a,b,c)$.

\iind We may rule out $\B(a,b,c)$, since by theorem~4.3(ii) it would imply
$\seg ab \shorter \seg ac$.

\iind So in fact $a \sim_b c$.

\ind This shows that $\seg ac \shorter \seg ab \imp a \sim_b c$.

\ind Similarly $\seg ac \shorter \seg bc \imp a \sim_b c$.

\ind Hence $\seg ac \shorter \seg ab;\seg bc \imp a \sim_b c$.

This shows that $\forall l\ \forall a,b,c\from l\ (a \sim_b c \iff \seg ac
\shorter \seg ab;\seg bc)$.

\medbreak

(viii)

Consider any points $a,b,c,d$ such that $\B(a,c,b)$ and $\B(a,d,b)$.

\ind Then $a \apart b$ and $a,b,c,d \in ab$,

\ind so by theorem~4.4(v) $c \apart d \OR \seg cd \shorter \seg ab$.

\ind Suppose $c \apart d$.

\iind Since $\B(a,c,b)$ theorem~2.1(v) gives $\B(a,c,d) \OR \B(d,c,b)$.

\iind If $\B(a,c,d)$ then by theorem~4.3(ii) $\seg cd \shorter \seg ad \shorter
\seg ab$.

\iind If $\B(d,c,b)$ then by theorem~4.3(ii) $\seg cd \shorter \seg db \shorter
\seg ab$.

\iind Thus in both cases $\seg cd \shorter \seg ab$.

\ind This shows that $c \apart d \imp \seg cd \shorter \seg ab$.

\ind Thus in both cases $\seg cd \shorter\seg ab$.

This shows that $\forall a,b,c,d\ (\B(a,c,b) \and \B(a,d,b) \imp \seg cd
\shorter \seg ab)$. \qed }

\theorem 4.7. (Addition of line segments)

\item{(i)} $\forall a,b,c,a',b',c'\ (\s ac \imp b \out \seg ac \OR \s ab \OR \s
bc)$

\item{(ii)} $\forall a,b,c\ \forall m\ \forall a',b',c'\from m\ (\B(a,b,c)
\imp \B(a',b',c') \OR \s ab \OR \s bc \OR \l ac)$

\item{(iii)} $\forall a,b,c,a',b',c'\ (\B(a,b,c) \and \B(a',b',c') \and \C ab
\and \C bc \imp \C ac)$

\item{(iv)} $\forall a,b,c,a',b',c'\ (\B(a,b,c) \and
a',b',c'\,\text{contralinear} \imp \s ab \OR \s bc \OR \l ac)$

\item{(v)} $\forall a,b,c,a',b',c'\ (\B(a,b,c) \and \seg ab \longereq
\seg{a'}{b'} \and \seg bc \longereq \seg{b'}{c'} \and \seg ac \shortereq
\seg{a'}{c'} \imp \B(a',b',c'))$

\indentedlayout{

\proof

(i)

Consider any points $a,b,c,a',b',c'$ such that $\s ac$.

\ind By theorem~4.4(i) $a' \apart c'$,

\ind so $a' \apart b' \OR b' \apart c'$.~(1)

\ind Suppose $b' \apart c'$.

\iind Choose a point $d$ such that $\B(a',d,c')$.

\iind Then $a' \apart d$,

\iind so by theorem~4.4(v) $a \apart c \OR \seg ac \shorter \seg{a'}d$.

\iind Suppose $a \apart c$.

\iiind By theorem~4.3(iv) choose the point $e \sim_{a'} c'$ such that
$\seg{a'}e \cong \seg ac$.

\iiind Then $\seg{a'}e \cong \s ac$,

\iiind so by theorem~4.3(v) $\B(a',e,c')$.

\iiind Thus $\exists e\ (\B(a',e,c') \and \seg ac \shortereq \seg{a'}e)$.

\iind This shows that $a \apart c \imp \exists e\ (\B(a',e,c') \and \seg ac
\shortereq \seg{a'}e)$.

\iind Suppose $\seg ac \shorter \seg{a'}d$.

\iiind Then, choosing $e$ as $d$, we have $\exists e\ (\B(a',e,c') \and
\seg ac \shortereq \seg{a'}e)$.

\iind This shows that $\seg ac \shorter \seg{a'}d \imp \exists e\ (\B(a',e,c')
\and \seg ac \shortereq \seg{a'}e)$.

\iind Thus in both cases $\exists e\ (\B(a',e,c') \and \seg ac \shortereq
\seg{a'}e)$.

\iind Choose such a point $e$.

\iind By theorem~4.3(iv) choose the point $f \sim_{c'} b'$ such that
$\seg{c'}f \cong \seg{c'}e$.

\iind Since $f \sim_{c'} b'$ choose a point $g$ such that $\B(c',g,f)$ and
$\B(c',g,b')$.

\iind By theorem~4.3(ii) $\seg{b'}g \shorter \seg{b'}{c'}$,

\iind so $\seg{b'}g \shorter \seg bc \OR \s bc$.

\iind Suppose $\seg{b'}g \shorter \seg bc$.

\iiind By theorem~4.3(ii) $\seg{c'}g \shorter \seg{c'}f \cong \seg{c'}e$,

\iiind so by axiom~4.4 $e \out \seg{a'}{c'} \OR \seg{a'}{c'} \longer
\seg{a'}{c'} \OR \seg{a'}e \shorter \seg{a'}g$.

\iiind But by theorem~2.40(ix) $e \in \seg{a'}{c'}$,

\iiind so in fact $\seg{a'}e \shorter \seg{a'}g$,

\iiind so, since $\seg ac \shortereq \seg{a'}e$, this gives $\seg ac \shorter
\seg{a'}g$.

\iiind Since $\seg{b'}g \shorter \seg bc$, axiom~4.4 gives $b \out \seg ac \OR
\seg ac \longer \seg{a'}g \OR \s ab$,

\iiind which reduces to $b \out \seg ac \OR \s ab$.

\iind This shows that $\seg{b'}g \shorter \seg bc \imp b \out \seg ac \OR \seg
ab \shorter \seg{a'}{b'}$.

\iind Combining the two cases, $b \out \seg ac \OR \s ab \OR \s bc$.

\ind This shows that $b' \apart c' \imp b \out \seg ac \OR \seg ab \shorter
\seg{a'}{b'} \OR \s bc$.~(2)

\ind Similarly (swapping $a,a' \leftrightarrow c,c'$), $b' \apart a' \imp b
\out \seg ca \OR \seg cb \shorter \seg{c'}{b'} \OR \seg ba \shorter
\seg{b'}{a'}$.~(3)

\ind By (1), (2) and (3), $b \out \seg ac \OR \s ab \OR
\s bc$.

This shows that $\forall a,b,c,a',b',c'\ (\s ac \imp b \out \seg ac \OR \s ab
\OR \s bc)$.

\medbreak

(ii)

Consider any points $a,b,c$ such that $\B(a,b,c)$, and any line $m$ and points
$a',b',c'\from m$.

\ind Choose the line $l \equiv ab$, giving $a,b,c\in l$.

\ind By theorem~4.3(ii) $\seg ab \shorter \seg ac$,

\ind so $\s ab \OR \seg{a'}{b'} \shorter \seg{a'}{c'} \OR \seg{a'}{c'} \shorter
\seg ac$,~(1)

\ind so by theorem~4.2(ii) $\s ab \OR b' \apart c' \OR \seg{a'}{c'} \shorter
\seg ac$.~(2)

\ind Similarly by theorem~4.3(ii) $\seg bc \shorter \seg ac$,

\ind so $\s bc \OR \seg{b'}{c'} \shorter \seg{a'}{c'} \OR \seg{a'}{c'} \shorter
\seg ac$,~(3)

\ind so by theorem~4.2(ii) $\s bc \OR b' \apart a' \OR \seg{a'}{c'} \shorter
\seg ac$.~(4)

\ind Since $a \apart c$, theorem~4.4(v) gives $a' \apart c' \OR \seg{a'}{c'}
\shorter \seg ac$.~(5)

\ind Suppose $\apart\!(a',b',c')$.

\iind Then $\B(a',b',c') \OR \B(b',c',a') \OR \B(c',a',b')$.

\iind Suppose $\B(b',c',a')$.

\iiind By theorem~4.3(ii) $\seg{a'}{c'} \shorter \seg{a'}{b'}$, and hence
$\NOT\,\seg{a'}{b'} \shorter \seg{a'}{c'}$,

\iiind so by (1) $\s ab \OR \seg{a'}{c'} \shorter \seg ac$.

\iind This shows that $\B(b',c',a') \imp \s ab \OR \seg{a'}{c'} \shorter \seg
ac$.

\iind Suppose $\B(c',a',b')$.

\iiind By theorem~4.3(ii) $\seg{a'}{c'} \shorter \seg{b'}{c'}$, and hence
$\NOT\,\seg{b'}{c'} \shorter \seg{a'}{c'}$,

\iiind so by (3) $\s bc \OR \seg{a'}{c'} \shorter \seg ac$.

\iind This shows that $\B(c',a',b') \imp \s bc \OR \seg{a'}{c'} \shorter \seg
ac$.

\iind Combining the three cases, $\B(a',b',c') \OR \s ab \OR \s bc \OR
\seg{a'}{c'} \shorter \seg ac$.

\ind This shows that $\apart\!(a',b',c') \imp \B(a',b',c') \OR \seg ab \shorter
\seg{a'}{b'} \OR \s bc \OR \seg{a'}{c'} \shorter \seg ac$.~(6)

\ind By (2), (4), (5) and (6), $\B(a,b,c) \imp \B(a',b',c') \OR \seg ab
\shorter \seg{a'}{b'} \OR \s bc \OR \seg ac \longer \seg{a'}{c'}$.

This shows that $\forall a,b,c\ \forall m\ \forall a',b',c'\from m\ (\B(a,b,c)
\imp \B(a',b',c') \OR \s ab \OR {\seg bc \shorter \seg{b'}{c'}} \OR \l ac)$.

\medbreak

(iii)

Consider any points $a,b,c,a',b',c'$ such that $\B(a,b,c)$ and $\B(a',b',c')$
and $\C ab$ and $\C bc$.

\ind Then $b \in \seg ac$,

\ind so by the contrapositive of part~(i) $\NOT\,\s ac$.

\ind Similarly, $b' \in \seg{a'}{c'}$,

\ind so by the contrapositive of part~(i) $\NOT\,\seg{a'}{c'} \shorter \seg ac$,

\ind so $\C ac$.

This shows that $\forall a,b,c,a',b',c'\ (\B(a,b,c) \and \B(a',b',c') \and \C ab
\and \C bc \imp \C ac)$.

\medbreak

(iv)

Consider any points $a,b,c,a',b',c'$ such that $\B(a,b,c)$ and $a',b',c'$ are
contralinear.

\ind Then $b \apart c$ and $a' \apart b'$,

\ind so by axiom~4.2 choose a point $c^*$ such that $\B(a',b',c^*)$ and $\seg bc
\cong \seg{b'}{c^*}$.

\ind By axiom~4.5 choose points $e',c''$ such that $e' \in a'b'$ and
$\B(c',e',c'')$ and $\seg{a'}{c'} \cong \seg{a'}{c''}$ and $\seg{b'}{c'} \cong
\seg{b'}{c''}$.

\ind Choose a plane $P \equiv a'b'c'$.

\ind Then $c^*,e' \in a'b' \liesin P$ and $c'' \in c'e' \liesin P$.

\ind Since $c^* \in a'b'$ but $c' \out a'b'$ we have $c^* \apart c'$,

\ind and also $c'c'' \apart a'b'$,

\ind so $c'c'' \meets_{e'} a'b'$,

\ind so $c'' \out a'b'$,

\ind so $c'' \apart c^*$,

\ind giving $\apart\!(c^*,c'',c')$,

\ind so by axiom~4.6 $\seg{a'}{c'} \incong \seg{a'}{c^*};\seg{a'}{c''} \OR
\seg{b'}{c'} \incong \seg{b'}{c^*}; \seg{b'}{c''} \OR a',c^*,c'',c' \text{
contraplanar}$

\ind $\OR b',c^*,c'',c' \text{ contraplanar}$,

\ind which simplifies to $\seg{a'}{c'} \incong \seg{a'}{c^*} \OR
\seg{b'}{c'} \incong \seg bc$,

\ind so $\seg{a'}{c'} \incong \seg ac \OR \seg ac \incong \seg{a'}{c^*} \OR
\seg{b'}{c'} \incong \seg bc$.~(1)

\ind Note that since $\B(a,b,c)$ and $\B(a',b',c^*)$ theorem~2.40(ix) gives
$b \in \seg ac$ and $b' \in \seg{a'}{c^*}$.

\ind Suppose $\s ac$.

\iind By part~(i) $b \out \seg ac \OR \s ab \OR \s bc$,

\iind which simplifies to $\s ab \OR \s bc$.

\ind This shows that $\s ac \imp \s ab \OR \s bc$.~(2)

\ind Suppose $\seg ac \shorter \seg{a'}{c^*}$.

\iind By part~(i) $b \out \seg ac \OR \s ab \OR \seg bc \shorter
\seg{b'}{c^*}$,

\iind which simplifies to $\s ab$.

\ind This shows that $\seg ac \shorter \seg{a'}{c^*} \imp \s ab$.~(3)

\ind Suppose $\seg{a'}{c^*} \shorter \seg ac$.

\iind By part~(i) $b' \out \seg{a'}{c^*} \OR \seg{a'}{b'} \shorter \seg ab \OR
\seg{b'}{c^*} \shorter \seg bc$,

\iind which simplifies to $\seg{a'}{b'} \shorter \seg ab$,

\iind so by axiom~4.4 $b \out \seg ac \OR \l ac \OR \s bc$,

\iind which simplifies to $\l ac \OR \s bc$.

\ind This shows that $\seg{a'}{c^*} \shorter \seg ac \imp \l ac \OR \s bc$.~(4)

\ind Suppose $\seg bc \longer \seg{b'}{c'}$.

\iind By axiom~4.4 $b \out \seg ac \OR \l ac \OR \s ab$,

\iind which simplifies to $\l ac \OR \s ab$.

\ind This shows that $\seg bc \longer \seg{b'}{c'} \imp \l ac \OR \s ab$.~(5)

\ind By (1), (2), (3), (4) and (5), $\s ab \OR \s bc \OR \l ac$.

This shows that $\forall a,b,c,a',b',c'\ (\B(a,b,c) \and
a',b',c'\,\text{contralinear} \imp \s ab \OR \s bc \OR \l ac)$.

\medbreak

(v)

Consider any points $a,b,c,a',b',c'$ such that $\B(a,b,c)$ and $\seg ab
\longereq \seg{a'}{b'}$ and $\seg bc \longereq \seg{b'}{c'}$ and $\seg ac
\shortereq \seg{a'}{c'}$.

\ind Since $a\apart c$, theorem~4.4(iv) gives $\seg aa
\shorter \seg ac \shortereq \seg{a'}{c'}$,

\ind so by theorem~4.4(i) $a' \apart c'$,

\ind and by the contrapositive of part~(iv) $a',b',c'$ are not contralinear,

\ind so by theorem~1.5(iv) $a',b',c'$ are collinear,

\ind so by part~(ii) $\B(a',b',c')$.

This shows that $\forall a,b,c,a',b',c'\ (\B(a,b,c) \and \seg ab \longereq
\seg{a'}{b'} \and \seg bc \longereq \seg{b'}{c'} \and \seg ac \shortereq
\seg{a'}{c'} \imp \B(a',b',c'))$. \qed }

\theorem 4.8. (Triangle inequality)

\item{(i)} $\forall a,b,c,a',b',c'\ (b \in \seg ac \and \seg ab \longereq
\seg{a'}{b'} \and \seg bc \longereq \seg{b'}{c'} \imp \seg ac \longereq
\seg{a'}{c'})$

\item{(ii)} $\forall a,b,c,a',b',c'\ (b \in \seg ac \and b' \out \seg{a'}{c'}
\imp \s ab \OR \s bc \OR \l ac)$

\indentedlayout{

\proof

(i) is simply the contrapositive of theorem~4.7(i).

\medbreak

(ii)

Consider any points $a,b,c,a',b',c'$ such that $b \in \seg ac$ and $b' \out
\seg{a'}{c'}$.

\ind By theorem~2.40(iv) $b' \apart a',c'$,

\ind so by theorem~4.4(v) (positive line segments) $b \apart a \OR \s ab$ and
$b \apart c \OR \s bc$.

\ind Suppose $b \apart a,c$.

\iind By theorem~2.40(xi) $\B(a,b,c)$.

\iind By the closest-point hypothesis (lsCPH and theorem~4.1) choose a point
$c^* \from a'b'$ such that $c' \apart c^* \imp c' \out a'b'$.

\iind By theorem~4.7(ii) $\B(a',b',c^*) \OR \s ab \OR \seg bc \shorter
\seg{b'}{c^*} \OR \seg ac \longer \seg{a'}{c^*}$.

\iind Suppose $\B(a',b',c^*)$.

\iiind Since $b' \out \seg{a'}{c'}$ theorem~2.39(ii) gives
$b' \out \seg{a'}{c^*} \OR c^* \apart c'$;

\iiind but by theorem~2.40(ix) $b' \in \seg{a'}{c^*}$,

\iiind so in fact $c^* \apart c'$.

\iind This shows that $\B(a',b',c^*) \imp c^* \apart c'$.

\iind If $\seg bc \shorter \seg{b'}{c^*}$ then by theorem~4.2(iv) $c^* \apart
c' \OR \s bc$.

\iind If $\seg ac \longer \seg{a'}{c^*}$ then by theorem~4.2(iii) $c^* \apart
c' \OR \l ac$.

\iind Combining the four cases, $c^* \apart c' \OR \s ab \OR \s bc \OR \l ac$.

\iind Suppose $c^* \apart c'$.

\iiind Then $c' \out a'b'$,

\iiind so by theorem~4.7(iv) $\s ab \OR \s bc \OR \l ac$.

\iind This shows that $c^* \apart c' \imp \s ab \OR \s bc \OR \l ac$.

\iind Thus in all cases $\s ab \OR \s bc \OR \l ac$.

\ind This shows that $b \apart a,c \imp \s ab \OR \s bc \OR \l ac$.

\ind Thus in all cases $\s ab \OR \s bc \OR \l ac$.

This shows that $\forall a,b,c,a',b',c'\ (b \in \seg ac \and b' \out
\seg{a'}{c'} \imp \s ab \OR \s bc \OR \l ac)$. \qed }

\theorem 4.9.

\item{(i)} $\forall^\# a,b\ \forall c \from ab\ \forall^\# c',d'\
\exists d\ (\T(a,b,c,d) \and \seg{c'}{d'} \cong \seg cd)$

\item{(ii)} $\forall a,b,c,d\ (\T(a,b,c,d) \and \seg ab \cong \seg cd \and
a \apart c \imp \T(a,c,b,d))$

\medskip\f
(Recall the $\T$ relation defined just before theorem~2.27.)

\indentedlayout{

\proof

(i)

Consider any points $a,b,c,c',d'$ such that $a \apart b$ and $c \in ab$ and $c'
\apart d'$.

\ind Choose a point $d_0\from ab$ such that $c \apart d_0$.

\ind By axiom~4.2 choose a point $d_1$ such that $\B(d_0,c,d_1)$ and
$\seg{c'}{d'} \cong \seg c{d_1}$,

\ind and choose a point $d_2$ such that $\B(d_2,c,d_1)$ and
$\seg{c'}{d'} \cong \seg c{d_2}$.

\ind Then $d_1,d_2 \in ab$.

\ind By theorem~2.27(viii) $\T(d_2,c,c,d_1)$.

\ind By theorem~2.27(vi) $\T(a,b,c,d_2) \OR \T(b,a,c,d_2)$.

\ind If $\T(b,a,c,d_2)$ then by theorem~2.27(ii) $\T(a,b,d_2,c)$, so by
theorem~2.27(v) $\T(a,b,c,d_1)$.

\ind Thus $\T(a,b,c,d_2) \OR \T(a,b,c,d_1)$.

\ind Thus $\exists d\ (\T(a,b,c,d) \and \seg{c'}{d'} \cong \seg cd)$.

This shows that $\forall^\# a,b\ \forall c \from ab\ \forall^\# c',d'\ \exists
d\ (\T(a,b,c,d) \and \seg{c'}{d'} \cong \seg cd)$.

\medbreak

(ii)

Consider any points $a,b,c,d$ such that $\T(a,b,c,d)$ and $\seg ab \cong \seg
cd$ and $a \apart c$.

\ind Choose points $e,f$ such that $\B(e,a,b)$ and $\B(a,b,f)$ and $\B(e,c,d)$
and $\B(c,d,f)$.

\ind Then $\B_4(e,a,b,f)$ and $\B_4(e,c,d,f)$, so $\B(e,a,f)$ and $\B(e,b,f)$
and $\B(e,c,f)$ and $\B(e,d,f)$, so $a \sim_e c$ and $b \sim_e d$,

\ind so by theorem~2.23(xi) $\B(e,a,c) \OR \B(e,c,a)$.

\ind Suppose $\B(e,a,c)$.

\iind By theorem~4.3(ii) $\seg ea \shorter \seg ec$.

\iind An instance of axiom~4.4 is
$\seg ce \longer \seg ae \imp c \out \seg de \OR \seg de \longer \seg be \OR
\seg dc \shorter \seg ba$.

\iind Since $\B(e,c,d)$ theorem~2.40(ix) gives $c \in \seg de$.

\iind So in fact $\seg de \longer \seg be$,

\iind so by theorem~4.3(v) $\B(e,b,d)$.

\iind Since $\B(e,a,c)$ and $\B(e,c,f)$, we have $\B_4(e,a,c,f)$, so
$\B(a,c,f)$.

\iind Since $\B(e,b,d)$ and $\B(e,d,f)$, we have $\B_4(e,b,d,f)$, so
$\B(b,d,f)$.

\iind Thus $\T(a,c,b,d)$.

\ind This shows that $\B(e,a,c) \imp \T(a,c,b,d)$.

\ind Similarly (swapping $a,b \leftrightarrow c,d$) $\B(e,c,a) \imp
\T(c,a,d,b)$.

\ind By theorem~2.27(ii) both cases imply $\T(a,c,b,d)$.

This shows that $\forall a,b,c,d\ (\T(a,b,c,d) \and \seg ab \cong \seg cd \and a
\apart c \imp \T(a,c,b,d))$. \qed }

\theorem 4.10. (Consequences of axiom~4.7)

\item{(i)} $\forall a,b,c,d,a',b',c',d'\ (\B(a,b,c) \and \B(a',b',c') \and
\s bd \imp \I ab \OR \newline \I bc \OR \s ad \OR \s cd)$

\item{(ii)} $\forall^\# b,c\ \forall a\from bc\ \forall^\# b',c'\ \forall
a'\from b'c'\ \forall d,d'\ (\I ad \imp \I ab \OR \I bc \OR \I ac \OR \I bd \OR
\I cd)$

\item{(iii)} $\forall^\# b,c\ \forall a\from bc\ \forall^\# b',c'\ \forall
a'\from b'c'\ \forall d,d'\ (\C ab \and \C bc \and \C ac \and \C bd \and \C cd
\imp \C ad)$

\item{(iv)} $\forall a,b,c,d,a',b',c',d'\ (a \apart b,c,d \and c \sim_a d \and
c' \sim_{a'} d' \and \C ab \and \C ac \and \C ad \and \s bc \imp \s bd)$

\indentedlayout{

\proof

(i)

Consider any points $a,b,c,d,a',b',c',d'$ such that $\B(a,b,c)$ and
$\B(a',b',c')$ and $\s bd$.

\ind Choose a point $e$ such that $\B(e,a,b)$.

\ind By axiom~4.2 choose a point $e'$ such that $\B(e',a',b')$ and $\C ea$.

\ind By theorem~4.7(i) $\s eb \imp a \out \seg eb \OR \s ea \OR \s ab$

\ind and $\seg{e'}{b'} \shorter \seg eb \imp a' \out \seg{e'}{b'} \OR
\seg{e'}{a'} \shorter \seg ea \OR \seg{a'}{b'} \shorter \seg ab$,

\ind but by theorem~2.40(ix) $a \in \seg eb$ and $a' \in \seg{e'}{b'}$,

\ind so we have $\s eb \imp \s ab$ and $\seg{e'}{b'} \shorter \seg eb \imp
\seg{a'}{b'} \shorter \seg ab$.~(1)

\ind An instance of axiom~4.7 is $\B(b,a,e) \and \B(b',a',e') \and \s bd \imp
\I ba \OR \I ae \OR \s ad \OR \l ed$.

\ind Applying this gives $\I ab \OR \s ad \OR \l ed$.~(2)

\ind Suppose $\l ed$.

\iind Then $\B_4(e,a,b,c)$ and $\B_4(e',a',b',c')$, so
$\B(e,b,c)$ and $\B(e',b',c')$.

\iind An instance of axiom~4.7 is $\B(e',b',c') \and \B(e,b,c) \and
\seg{e'}{d'} \shorter \seg ed \imp \seg{e'}{b'} \incong \seg eb \OR
\seg{b'}{c'} \incong \seg bc \OR \seg{b'}{d'} \shorter \seg bd \OR \seg{c'}{d'}
\longer \seg cd$.

\iind Applying this gives $\I eb \OR \I bc \OR \s cd$,

\iind so, using (1), $\I ab \OR \I bc \OR \s cd$.

\ind This shows that $\l ed \imp \I ab \OR \I bc \OR \s cd$.~(3)

\ind By (2) and (3), $\I ab \OR \I bc \OR \s ad \OR \s cd$.

This shows that $\forall a,b,c,d,a',b',c',d'\ (\B(a,b,c) \and \B(a',b',c') \and
\s bd \imp \I ab \OR \I bc \OR \s ad \OR \s cd)$.

\medbreak

(ii)

Consider any points $a,b,c,d,a',b',c',d'$ such that $b \apart c$ and $a \in bc$
and $b' \apart c'$ and $a' \in b'c'$ and $\I ad$.

\ind Since $\I ad$, theorem~4.2(iii,iv) gives $a \apart b \OR a' \apart b' \OR
\I bd$.

\ind Also, by theorem~4.4(v) $a' \apart b' \imp a \apart b \OR \s ab$.

\ind So $a \apart b \OR \s ab \OR \I bd$.~(1)

\ind Similarly $a \apart c \OR \s ac \OR \I cd$.~(2)

\ind Suppose $a \apart b,c$.

\iind Then $\apart\!(a,b,c)$, where $a,b,c$ are collinear,

\iind so by axiom~2.6 $\B(a,b,c) \OR \B(a,c,b) \OR \B(c,a,b)$.~(3)

\iind Suppose $\B(a,b,c)$.

\iiind By theorem~4.7(ii) $\B(a',b',c') \OR \s ab \OR \s bc \OR \l ac$.

\iiind If $\B(a',b',c')$ then by axiom~4.7 $\s ad \imp
\I ab \OR \I bc \OR \s bd \OR \l cd$ and also
$\seg{a'}{d'} \shorter \seg ad \imp \seg{a'}{b'} \incong \seg ab \OR
\seg{b'}{c'} \incong \seg bc \OR \seg{b'}{d'} \shorter \seg bd \OR \seg{c'}{d'}
\longer \seg cd$.

\iiind Hence $\I ab \OR \I bc \OR \l ac \OR \I bd \OR \I cd$.

\iind This shows that $\B(a,b,c) \imp \I ab \OR \I bc \OR \l ac \OR \I bd \OR \I
cd$.~(4)

\iind Similarly, swapping $b,b' \leftrightarrow c,c'$,

\iind $\B(a,c,b) \imp \I ac \OR \I bc \OR \l ab \OR \I cd \OR \I bd$.~(5)

\iind Suppose $\B(c,a,b)$.

\iiind By theorem~4.7(ii) $\B(c',a',b') \OR \s ca \OR \s ab \OR \l cb$.

\iiind If $\B(c',a',b')$ then by part~(i) $\s ad \imp
\I ca \OR \I ab \OR \s cd \OR \s bd$ and
$\seg{a'}{d'} \shorter \seg ad \imp \seg{c'}{a'} \incong \seg ca \OR
\seg{a'}{b'} \incong \seg ab \OR \seg{c'}{d'} \shorter \seg cd \OR \seg{b'}{d'}
\shorter \seg bd$.

\iiind Hence $\I ab \OR \l bc \OR \I ac \OR \I bd \OR \I cd$.

\iind This shows that $\B(c,a,b) \imp \I ab \OR \l bc \OR \I ac \OR \I bd \OR
\I cd$.~(6)

\iind By (3), (4), (5) and (6), $\I ab \OR \I bc \OR \I ac \OR \I bd \OR \I
cd$.

\ind This shows that $a \apart b,c \imp \I ab \OR \I bc \OR \I ac \OR \I bd \OR
\I cd$.~(7)

\ind By (1), (2) and (7), $\I ab \OR \I bc \OR \I ac \OR \I bd \OR \I cd$.

This shows that $\forall^\# b,c\ \forall a\from bc\ \forall^\# b',c'\ \forall
a'\from b'c'\ \forall d,d'\ (\I ad \imp \I ab \OR \I bc \OR \I ac \OR \I bd \OR
\I cd)$.

\medbreak

(iii) follows by contraposing (ii).

\medbreak

(iv)

Consider any points $a,b,c,d,a',b',c',d'$ such that $a \apart b,c,d$ and $c
\sim_a d$ and $c' \sim_{a'} d'$ and $\C ab$ and $\C ac$ and $\C ad$ and $\s bc$.

\ind By theorem~4.4(v) $a' \apart b',c',d'$.

\ind Since $c \sim_a d$, choose a point $e$ such that $\B(e,a,c)$ and
$\B(e,a,d)$.

\ind By axiom~4.2 choose a point $e'$ such that $\B(e',a',c')$ and $\C ea$.

\ind Since $c' \sim_{a'} d'$, choose a point $f'$ such that $\B(a',c',f')$ and
$\B(a',d',f')$.

\ind Then $\B_4(e',a',c',f')$, so $\B(e',a',f')$,

\ind so $\B_4(e',a',d',f')$, so $\B(e',a',d')$.

\ind An instance of axiom~4.7 is $\B(c,a,e) \and \B(c',a',e') \and \s cb \imp
\I ca \OR \I ae \OR \s ab \OR \l eb$.

\ind Applying this gives $\l be$.

\ind Another instance of axiom~4.7 is $\B(e',a',d') \and \B(e,a,d) \and
\seg{e'}{b'} \shorter \seg eb \imp \seg{e'}{a'} \incong \seg ea \OR
\seg{a'}{d'} \incong \seg ad \OR \seg{a'}{b'} \shorter \seg ab \OR \seg{d'}{b'}
\longer \seg db$.

\ind Applying this gives $\s bd$.

This shows that $\forall a,b,c,d,a',b',c',d'\ (a \apart b,c,d \and c \sim_a d
\and c' \sim_{a'} d' \and \C ab \and \C ac \and \C ad \and \s bc \imp \s bd)$.
\qed }

\theorem 4.11. For any $n \ge 1$,
$$\eqalign{
\forall^\# a_1,b_1 \cdots \forall^\# a_n,b_n\ \exists d_1,\ldots d_n\
(&\B(a_1,d_1,b_1) \and \cdots \and \B(a_n,d_n,b_n) \and \cr
&\seg{a_1}{d_1} \cong \seg{a_2}{d_2} \cong \cdots \cong \seg{a_n}{d_n}).
}$$

\indentedlayout{

\proof Call this formula $P_n$. The proof is by induction on $n$.

$P_1$ is $\forall^\# a_1,b_1\ \exists d_1\ \B(a_1,d_1,b_1)$, which is immediate.

Consider any $n\ge 1$ such that $P_n$ holds.

\ind Consider any points $a_1,b_1,\ldots a_{n+1},b_{n+1}$ such that
$a_1 \apart b_1$, \dots $a_{n+1} \apart b_{n+1}$.

\iind By $P_n$, choose points $e_1,\ldots e_n$ such that $\B(a_1,e_1,b_1),
\ldots \B(a_n,e_n,b_n)$ and $\seg{a_1}{e_1} \cong \cdots \cong \seg{a_n}{e_n}$.

\iind By theorem~4.3(iv) choose the point $e^* \sim_{a_{n+1}} b_{n+1}$ such that
$\seg{a_{n+1}}{e^*} \cong \seg{a_1}{e_1}$.

\iind Choose a point $d_{n+1}$ such that $\B(a_{n+1},d_{n+1},b_{n+1})$ and
$\B(a_{n+1},d_{n+1},e^*)$.

\iind For each $i:\set{1,\ldots n}$, use theorem~4.3(iv) to choose the point
$d_i$ such that $d_i \sim_{a_i} e_i$ and $\seg{a_i}{d_i} \cong
\seg{a_{n+1}}{d_{n+1}}$.

\iind Consider any $i:\set{1,\ldots n}$.

\iiind Now, $d_{n+1} \sim_{a_{n+1}} b_{n+1} \sim_{a_{n+1}} e^*$, so
theorem~4.5(ii) gives $\seg{d_i}{e_i} \cong \seg{d_{n+1}}{e^*}$,

\iiind so by theorem~4.7(v) $\B(a_i,d_i,e_i)$,

\iiind so $\B_4(a_i,d_i,e_i,b_i)$, so $\B(a_i,d_i,b_i)$.

\iind This shows that $\B(a_1,d_1,b_1)\and\cdots\and\B(a_n,d_n,b_n)$.

\iind Thus $\exists d_1,\ldots d_{n+1}\
(\B(a_1,d_1,b_1)\and\cdots\and\B(a_{n+1},d_{n+1},b_{n+1}) \and \seg{a_1}{d_1}
\cong \cdots \cong \seg{a_{n+1}}{d_{n+1}})$.

\ind This shows that $\forall^\# a_1,b_1\cdots \forall^\# a_{n+1},b_{n+1}\
\exists d_1,\ldots d_{n+1}\
(\B(a_1,d_1,b_1)\and\cdots\and \newline \B(a_{n+1},d_{n+1},b_{n+1}) \and
\seg{a_1}{d_1} \cong \cdots \cong \seg{a_{n+1}}{d_{n+1}})$.

\ind i.e., $P_{n+1}$.

This shows that $\forall n\ge 1\ (P_n \imp P_{n+1})$.

By induction it follows that $\forall n\ P_n$. \qed }

\theorem 4.12.

\item{(i)} $\forall^\#a_1,b_1\ \cdots\ \forall^\#a_n,b_n\ \exists^\#c,d\ \seg
cd \shorter \seg{a_1}{b_1},\ldots \seg{a_n}{b_n}$

\item{(ii)} $\forall a_1,b_1,\ldots a_n,b_n\ \exists c,d\ \seg{a_1}{b_1},\ldots
\seg{a_n}{b_n} \shorter \seg cd$

\indentedlayout{

\proof

(i)

Consider any separate points $a_1,b_1$, \dots\ separate points $a_n,b_n$.

\ind By theorem~4.11 choose points $d_1,\ldots d_n$ such that
$\B(a_1,d_1,b_1)$, \dots\ $B(a_n,d_n,b_n)$ and $\seg{a_1}{d_1} \cong
\seg{a_2}{d_2} \cong \cdots \cong \seg{a_n}{d_n}$.

\ind Then $a_1 \apart d_1$ and, for each $i:\set{1,\ldots n}$, by
theorem~4.3(ii) $\seg{a_1}{d_1} \cong \seg{a_i}{d_i} \shorter \seg{a_i}{b_i}$.

\ind Thus $\exists^\#c,d\ \seg cd \shorter \seg{a_1}{b_1},\ldots
\seg{a_n}{b_n}$.

This shows that $\forall^\#a_1,b_1\ \cdots\ \forall^\#a_n,b_n\ \exists^\#c,d\
\seg cd \shorter \seg{a_1}{b_1},\ldots \seg{a_n}{b_n}$.

\medbreak

(ii)

Consider any points $a_1,b_1,\ldots a_n,b_n$.

\ind Define an inductive hypothesis $P_k$, for $k:\set{0,\ldots n}$, as
$\exists c,d\ \seg{a_1}{b_1},\ldots \seg{a_k}{b_k} \shorter \seg cd$.

\ind $P_0$ holds vacuously.

\ind Consider any $k:\set{0,\ldots n-1}$ such that $P_k$ holds.

\iind Choose $c,d$ such $\seg{a_1}{b_1},\ldots \seg{a_k}{b_k} \shorter \seg cd$
(or if $k=0$ then instead choose any separate points $c,d$).

\iind By theorem~4.4(i) $c \apart d$,

\iind so by theorem~4.4(v) $a_{k+1} \apart b_{k+1} \OR \seg{a_{k+1}}{b_{k+1}}
\shorter \seg cd$.

\iind Suppose $a_{k+1} \apart b_{k+1}$.

\iiind By theorem~4.3(iv) choose the point $d'$ such that $d' \sim_c d$ and
$\seg c{d'} \cong \seg{a_{k+1}}{b_{k+1}}$.

\iiind Since $d' \sim_c d$ choose a point $d''$ such that $\B(c,d',d'')$ and
$\B(c,d,d'')$.

\iiind Then by theorem~4.3(ii) $\seg{a_{k+1}}{b_{k+1}} \cong \seg c{d'} \shorter
\seg c{d''}$

\iiind and $\seg{a_1}{b_1},\ldots \seg{a_k}{b_k} \shorter \seg cd \shorter
\seg c{d''}$.

\iiind Thus $P_{k+1}$ holds.

\iind This shows that $a_{k+1} \apart b_{k+1} \imp P_{k+1}$.

\iind It is immediate that $\seg{a_{k+1}}{b_{k+1}} \shorter \seg cd \imp
P_{k+1}$.

\iind Thus in both cases $P_{k+1}$ holds.

\ind Thus shows that $\forall k:\set{0,\ldots n-1}\ (P_k \imp P_{k+1})$.

\ind Hence by induction $P_n$ holds.

This shows that $\forall a_1,b_1,\ldots a_n,b_n\ \exists c,d\
\seg{a_1}{b_1},\ldots \seg{a_n}{b_n} \shorter \seg cd$. \qed }

\theorem 4.13. $\forall^\# a,b,c\ (\seg ab \cong \seg ac \imp \exists P\ (a \in
P \and b \simapart_P c))$

\indentedlayout{

\proof

Consider any points $a,b,c$ such that $\apart\!(a,b,c)$ and $\seg ab \cong \seg
ac$.

\ind By axiom~4.2 choose a point $b^*$ such that $\B(b,a,b^*)$ and $\seg ab
\cong \seg a{b^*}$.

\ind By theorem~1.19(i) choose a plane $Q$ such that $ab \meets_a Q$.

\ind Now, $b,b^* \in ab$ and $b,b^* \apart a$,

\ind so $b,b^* \out Q$,

\ind so $b \simapart_Q b^*$,

\ind so by theorem~2.15(i) $b \simapart_Q c \OR c \apart b^*$.

\ind By taking $P$ as $Q$, we have $b \simapart_Q c \imp \exists P\ (a \in P
\and b \simapart_P c)$.

\ind Suppose $c \apart b^*$.

\iind Then $\apart\!(b,b^*,c)$,

\iind so by axiom~4.3 $\seg ac \incong \seg ab;\seg a{b^*} \OR c \out bb^*$,

\iind i.e., $c \out bb^* = ab$,

\iind so choose a plane $R$ as $abc$.

\iind Choose a point $d$ such that $\B(b,d,c)$.

\iind Thus $d \in bc \liesin R$.

\iind Now, $a \out bc = bd = cd$,

\iind so $R = abd = acd$.

\iind By theorem~1.4(iv) choose a point $e$ such that $e \out R$.

\iind Thus $a,b,d,e$ are contraplanar, as are $a,c,d,e$.

\iind Choose a plane $P \equiv ade$.

\iind Then $a,d \in P$ and $b,c \out P$,

\iind so $b \simapart_P c$.

\iind Thus $\exists P\ (a \in P \and b \simapart_P c)$.

\ind This shows that $c \apart b^* \imp \exists P\ (a \in P \and b \simapart_P
c)$.

\ind Hence in both cases $\exists P\ (a \in P \and b \simapart_P c)$.

This shows that $\forall^\# a,b,c\ (\seg ab \cong \seg ac \imp \exists P\ (a \in
P \and b \simapart_P c))$. \qed }

\theorem 4.14. $\forall^\# a,b\ \forall^\# a',b'\ (a \apart a' \OR b \apart b'
\iff \seg ab \incong \seg{a'}{b'} \OR \halfline ab \apart \halfline{a'}{b'})$

\indentedlayout{

\proof

Consider any points $a,b,a',b'$ such that $a \apart b$ and $a' \apart b'$.

\ind The definition of $\apart$ for halflines gives $a \apart a' \imp
\halfline ab \apart \halfline{a'}{b'}$.~(1)

\ind Suppose $b \apart b'$.

\iind Since $a \apart b$, we have $a \apart a' \OR a' \apart b$.

\iind Suppose $a' \apart b$.

\iiind By theorem~2.9(i) choose a plane $P$ such that $a' \in P$ but $b,b' \out
P$.

\iiind By axiom~4.2 choose a point $b^*$ such that $\B(b',a',b^*)$ and
$\seg{a'}{b'} \cong \seg{a'}{b^*}$.

\iiind Now, $b^* \in a'b' \liesout P$, and $a' \in P$,

\iiind so $a'b' \meets_{a'} P$,

\iiind so $b^* \out P$,

\iiind so $b' \simapart_P b^*$.

\iiind Since $b,b' \out P$, theorem~2.14(v) gives $b \sim_P b' \OR b \simapart_P
b'$.

\iiind Theorem~2.61(x) gives $b \simapart_P b' \imp b \out \halfline{a'}{b'}$.

\iiind Suppose $b \sim_P b'$.

\iiiind Then $b \sim_P b' \simapart_P b^*$,

\iiiind so $b \apart b^*$,

\iiiind giving $\apart\!(b,b',b^*)$,

\iiiind so by axiom~4.3 $\seg{a'}b \incong \seg{a'}{b'};\seg{a'}{b^*} \OR b \out
b'b^*$,

\iiiind i.e., $\seg{a'}b \incong \seg{a'}{b'} \OR b \out a'b'$.

\iiiind By theorem~4.2(ii) $\seg{a'}b \incong \seg{a'}{b'} \imp a \apart a' \OR
\seg ab \incong \seg{a'}{b'}$.

\iiiind By theorem~2.61(viii), $b \out a'b' \imp b \out \halfline{a'}{b'}$.

\iiiind Combining the two cases, $a \apart a' \OR \seg ab \incong \seg{a'}{b'}
\OR b \out \halfline{a'}{b'}$.

\iiind This shows that $b \sim_P b' \imp a \apart a' \OR \seg ab \incong
\seg{a'}{b'} \OR b \out \halfline{a'}{b'}$.

\iiind Combining the two cases, $a \apart a' \OR \seg ab \incong \seg{a'}{b'}
\OR b \out \halfline{a'}{b'}$.

\iind This shows that $a' \apart b \imp a \apart a' \OR \seg ab \incong
\seg{a'}{b'} \OR b \out \halfline{a'}{b'}$.

\iind Combining the two cases, $a \apart a' \OR \seg ab \incong \seg{a'}{b'} \OR
b \out \halfline{a'}{b'}$,

\iind i.e., $\seg ab \incong \seg{a'}{b'} \OR \halfline ab \apart
\halfline{a'}{b'}$.

\ind This shows that $b \apart b' \imp \seg ab \incong \seg{a'}{b'} \OR
\halfline ab \apart \halfline{a'}{b'}$.~(2)

\ind Conversely, theorem~4.2(ii) gives $\seg ab \incong \seg{a'}{b'} \imp a
\apart a' \OR b \apart b'$,~(3)

\ind whereas theorem~2.61(vii) gives $\halfline ab \apart \halfline{a'}{b'}
\imp a \apart a' \OR b \apart b'$.~(4)

\ind By (1), (2), (3) and (4), $a \apart a' \OR b \apart b' \iff \seg ab
\incong \seg{a'}{b'} \OR \halfline ab \apart \halfline{a'}{b'}$.

This shows that $\forall^\# a,b\ \forall^\# a',b'\ (a \apart a' \OR b \apart b'
\iff \seg ab \incong \seg{a'}{b'} \OR \halfline ab \apart \halfline{a'}{b'})$.
\qed }

\theorem 4.15.

\item{(i)} $\forall l,m\ \forall^\# a,b\from l\ \forall a',b'\from m\ (\C ab
\imp \forall c\from l\ \exists c'\from m\ (\C ac \and \C bc))$

\item{(ii)} $\forall P\ \forall^\# a,b\from P\ \forall^\# c,d\ (c \sim_{ab,P} d
\imp \seg ac \incong \seg ad \OR \seg bc \incong \seg bd)$

\item{(iii)} $\forall^\text{cl}a,b,c\ \forall^\text{cl}a',b',d'\ (\seg ab
\cong \seg{a'}{b'} \imp \exists! c'\ (c' \simapart_{a'b',a'b'd'} d' \and
\C ac \and \C bc))$

\item{(iv)} $\forall^\text{cl}a,b,c\ \forall^\text{cl}a',b',d'\ (\seg ab
\cong \seg{a'}{b'} \imp \exists! c'\ (c' \sim_{a'b',a'b'd'} d' \and \C ac \and
\C bc))$

\indentedlayout{

\proof

(i)

Consider any lines $l,m$, any points $a,b\from l$ such that $a \apart b$, any
points $a',b'\from m$ such that $\C ab$, and any point $c\from l$.

\ind By theorem~4.4(v) $a' \apart b'$.

\ind Since $a \apart b$ we have $a \apart c \OR c \apart b$.

\ind Suppose $a \apart c$.

\iind Then $b \simapart_{al} c \OR b \sim_{al} c$.

\iind Suppose $b \simapart_{al} c$.

\iiind Then $\B(b,a,c)$.

\iiind By axiom~4.2 choose a point $c'$ such that $\B(b',a',c')$ and $\C ac$.

\iiind Then $c' \in m$,

\iiind and by theorem~4.7(iii) $\C bc$.

\iiind Thus $\exists c'\from m\ (\C ac \and \C bc)$.

\iind This shows that $b \simapart_{al} c \imp \exists c'\from m\ (\C ac \and
\C bc)$.

\iind Suppose $b \sim_{al} c$.

\iiind Then $b \sim_a c$.

\iiind By theorem~4.3(iv) choose the point $c' \sim_{a'} b'$ such that
$\C ac$.

\iiind Then $c' \in m$,

\iiind and by theorem~4.5(ii) $\C bc$.

\iiind Thus $\exists c'\from m\ (\C ac \and \C bc)$.

\iind This shows that $b \sim_{al} c \imp \exists c'\from m\ (\C ac \and \C
bc)$.

\iind Thus in both cases $\exists c'\from m\ (\C ac \and \C bc)$.

\ind This shows that $a \apart c \imp \exists c'\from m\ (\C ac \and \C
bc)$.

\ind Similarly (swapping $a,a' \leftrightarrow b,b'$), $c \apart b \imp \exists
c'\from m\ (\C ac \and \C bc)$

\ind Thus in both cases $\exists c'\from m\ (\C ac \and \C bc)$.

This shows that $\forall l,m\ \forall^\# a,b\from l\ \forall a',b'\from m\ (\C
ab \imp \forall c\from l\ \exists c'\from m\ (\C ac \and \C bc))$.

\medbreak

(ii)

Consider any plane $P$ and any points $a,b,c,d$ such that $a,b \in P$ and $a
\apart b$ and $c \apart d$ and $c \sim_{ab,P} d$.

\ind Then $c,d \in P$ and $c \out ab$,

\ind so by axiom~4.5 choose points $e,c^*$ such that $e \in ab$ and
$\B(c,e,c^*)$ and $\seg ac \cong \seg a{c^*}$ and $\seg bc \cong \seg b{c^*}$.

\ind Then $e \in ab \liesin P$ and $c^* \in ce \liesin P$.

\ind Since $c \out ab$ theorem~2.17(viii) gives $c \simapart_{ab,P} c^*$,

\ind so $d \simapart_{ab,P} c^*$,

\ind so $c,d \apart c^*$.

\ind An instance of axiom~4.6 is $\seg ac \incong \seg ad;\seg a{c^*} \OR
\seg bc \incong \seg bd;\seg b{c^*} \OR a,d,c^*,c \text{ contraplanar}
\OR b,d,c^*,c \text{ contraplanar}$,

\ind which simplifies to $\seg ac \incong \seg ad \OR \seg bc \incong \seg bd$.

This shows that $\forall P\ \forall^\# a,b\from P\ \forall^\# c,d\ (c
\sim_{ab,P} d \imp \seg ac \incong \seg ad \OR \seg bc \incong \seg bd)$.

\medbreak

(iii)

Consider any contralinear points $a,b,c$ and any contralinear points $a',b',d'$
such that $\C ab$.

\ind By axiom~4.5 choose points $e',c'$ such that $e' \in a'b'$ and
$\B(d',e',c')$ and $\C ac$ and $\C bc$.

\ind Then $e' \in a'b' \liesin a'b'd'$ and $c' \in d'e' \liesin a'b'd'$.

\ind Since $d' \out a'b'$ theorem~2.17(viii) gives $c' \simapart_{a'b',a'b'd'}
d'$.

\ind Thus $\exists c'\ (c' \simapart_{a'b',a'b'd'} d' \and \C ac \and \C bc)$.

\ind Now consider any $c'_1,c'_2$ such that $c'_1,c'_2 \simapart_{a'b',a'b'd'}
d'$ and $\seg ac \cong \seg{a'}{c'_1},\seg{a'}{c'_2}$ and $\seg bc \cong
\seg{b'}{c'_1},\seg{b'}{c'_2}$.

\iind Suppose $c'_1 \apart c'_2$.

\iiind Then $c'_1 \sim_{a'b',a'b'd'} c'_2$ and $\seg{a'}{c'_1} \cong
\seg{a'}{c'_2}$ and $\seg{b'}{c'_1} \cong \seg{b'}{c'_2}$,

\iiind which contradicts part~(ii).

\iind This shows that $c'_1 = c'_2$.

\ind This shows that $\exists^{\le1} c'\ (c' \simapart_{a'b',a'b'd'} d' \and \C
ac \and \C bc)$.

\ind Thus $\exists! c'\ (c' \simapart_{a'b',a'b'd'} d' \and \C ac \and \C bc)$.

This shows that $\forall^\text{cl}a,b,c\ \forall^\text{cl}a',b',d'\ (\C ab \imp
\exists! c'\ (c' \simapart_{a'b',a'b'd'} d' \and \C ac \and \C bc))$.

\medbreak

(iv)

Consider any contralinear points $a,b,c$ and any contralinear points $a',b',d'$
such that $\C ab$.

\ind Then $d' \in a'b'd'$ and $d' \out a'b'$,

\ind so by theorem~2.17(i) choose a point $d'' \in a'b'd'$ such that $d'' \out
a'b'$ and $d' \simapart_{a'b',a'b'd'} d''$.

\ind Then $\forall c'\ (c' \simapart_{a'b',a'b'd'} d'' \iff c'
\sim_{a'b',a'b'd'} d')$.

\ind Part~(iii) gives $\exists! c'\ (c' \simapart_{a'b',a'b'd'} d'' \and \C ac
\and \C bc)$.

\ind So $\exists! c'\ (c' \sim_{a'b',a'b'd'} d' \and \C ac \and \C bc)$.

This shows that $\forall^\text{cl}a,b,c\ \forall^\text{cl}a',b',d'\ (\C ab \imp
\exists! c'\ (c' \sim_{a'b',a'b'd'} d' \and \C ac \and \C bc))$. \qed }

\theorem 4.16. $\forall a,b,c,a',b',c'\ (a,b,c \text{ contralinear} \imp \I ab
\OR \I ac \OR \I bc \OR a',b',c' \text{ contralinear})$.

\indentedlayout{

\proof

Consider any points $a,b,c,a',b',c'$ such that $a,b,c$ are contralinear.

\ind Then $\apart\!(a,b,c)$,

\ind so by theorem~4.4(v) $a' \apart b' \OR \seg{a'}{b'} \shorter \seg ab$ and
$a' \apart c' \OR \seg{a'}{c'} \shorter \seg ac$ and $b' \apart c' \OR
\seg{b'}{c'} \shorter \seg bc$.

\ind Suppose $\apart\!(a',b',c')$.

\iind By axiom~4.2 choose a point $c_1$ such that $\B(c_1,a,b)$ and $\seg ac
\cong \seg a{c_1}$

\iind and choose $c_2$ such that $\B(c_1,a,c_2)$ and $\seg ac \cong \seg
a{c_2}$;

\iind similarly choose $c_1'$ such that $\B(c_1',a',b')$ and $\seg{a'}{c'}
\cong \seg{a'}{c_1'}$,

\iind and choose $c_2'$ such that $\B(c_1',a',c_2')$ and $\seg{a'}{c'} \cong
\seg{a'}{c_2'}$.

\iind Then $c_1,c_2 \in ab$ and $c_1',c_2' \in a'b'$.

\iind By theorem~4.7(i) $\seg b{c_1} \shorter \seg{b'}{c_1'} \imp a \out
\seg b{c_1} \OR \s ab \OR \seg a{c_1} \shorter \seg{a'}{c_1'}$

\iind and $\seg{b'}{c_1'} \shorter \seg b{c_1} \imp a' \out
\seg{b'}{c_1'} \OR \seg{a'}{b'} \shorter \seg ab \OR
\seg{a'}{c_1'} \shorter \seg a{c_1}$,

\iind but, since $\B(c_1,a,b)$ and $\B(c_1',a',b')$, theorem~2.40(ix) gives $a
\in \seg b{c_1}$ and $a' \in \seg{b'}{c_1'}$,

\iind so $\seg b{c_1} \incong \seg{b'}{c_1'} \imp \I ab \OR \I ac$. (1)

\iind Since $\B(c_1,a,b)$ and $\B(c_1,a,c_2)$, theorem~2.1(ix) gives
$\NOT\B(b,a,c_2)$,

\iind and since $\B(c_1',a',b')$ and $\B(c_1',a',c_2')$, theorem~2.1(ix) gives
$\NOT\B(b',a',c_2')$,

\iind so by theorem~4.5(i) $\I b{c_2} \imp \I ab \OR \I a{c_2}$,

\iind i.e., $\I b{c_2} \imp \I ab \OR \I ac$. (2)

\iind By axiom~4.5 choose points $e,c^*$ such that $e \in ab$,
$\B(c,e,c^*)$, $\seg ac \cong \seg a{c^*}$ and $\seg bc \cong \seg b{c^*}$.

\iind Choose a plane $P \equiv abc$.

\iind Then $c_1,c_2,e \in ab \liesin P$,

\iind so $c^* \in ce \liesin P$.

\iind Now, $c \out ab$, so $ce \apart ab$, so $ce \meets_e ab$, so $c^* \out
ab$,

\iind so $\apart\!(c,c^*,c_1)$,

\iind so by axiom~4.6 $\seg a{c_1} \incong \seg ac;\seg a{c^*} \OR \seg b{c_1}
\incong \seg bc;\seg b{c^*} \OR a,c,c^*,c_1 \text{ contraplanar}
\OR b,c,c^*,c_1 \text{ contraplanar}$,

\iind which simplifies to $\seg b{c_1} \incong \seg bc$,

\iind so $\I b{c_1} \OR \seg{b'}{c_1'} \incong \seg{b'}{c'} \OR \seg{b'}{c'}
\incong \seg bc$,

\iind so by (1) and theorem~4.2(ii) $\I ab \OR \I ac \OR c_1' \apart c' \OR
\I bc$. (3)

\iind Similarly $\apart\!(c,c^*,c_2)$,

\iind so by axiom~4.6 $\seg a{c_2} \incong \seg ac;\seg a{c^*} \OR \seg b{c_2}
\incong \seg bc;\seg b{c^*} \OR a,c,c^*,c_2 \text{ contraplanar}
\OR b,c,c^*,c_2 \text{ contraplanar}$,

\iind which simplifies to $\seg b{c_2} \incong \seg bc$,

\iind so $\I b{c_2} \OR \seg{b'}{c_2'} \incong \seg{b'}{c'} \OR \seg{b'}{c'}
\incong \seg bc$,

\iind so by (2) and theorem~4.2(ii) $\I ab \OR \I ac \OR c_2' \apart c' \OR
\I bc$. (4)

\iind Suppose $c_1',c_2' \apart c'$.

\iiind Then $\apart\!(c_1',c_2',c')$,

\iiind so by axiom~4.3 $\seg a{c'} \incong \seg a{c_1'};\seg a{c_2'} \OR c'
\out c_1'c_2'$,

\iiind which simplifies to $c' \out a'b'$,

\iiind i.e. $a',b',c'$ are contralinear.

\iind This shows that $c_1',c_2' \apart c' \imp a',b',c' \text{ contralinear}$.
(5)

\iind By (3), (4) and (5), $\I ab \OR \I ac \OR \I bc \OR a',b',c' \text{
contralinear}$.

\ind This shows that $\apart\!(a',b',c') \imp \I ab \OR \I ac \OR \I bc \OR
a',b',c' \text{ contralinear}$.

\ind Thus in all cases $\I ab \OR \I ac \OR \I bc \OR a',b',c' \text{
contralinear}$.

This shows that $\forall a,b,c,a',b',c'\ (a,b,c \text{ contralinear} \imp \I ab
\OR \I ac \OR \I bc \OR a',b',c' \text{ contralinear})$. \qed }

\subhead{4.2. Order and congruence of angles}

\defn Define order, difference and congruence relations on angles by
$$\eqalignno{
\angle abc \smaller \,& \angle{a'}{b'}{c'} \cr
&\text{iff}\quad \forall d,e,d',e'\ (\B(b,d,a) \and
\B(b,e,c) \and \B(b',d',a') \and \B(b',e',c') \cr
&\phantom{\text{iff}\quad \forall d,e,d',e'\ } \imp
\I bd \OR \I be \OR \s de) &(a)
\cr
&\text{iff}\quad \forall d,e,d',e'\ (\B(b,d,a) \and
\B(b,e,c) \and \B(b',d',a') \and \B(b',e',c') \and \cr
&\phantom{\text{iff}\quad \forall d,e,d',e'\ \ } \C bd \and \C be \imp \s de)
&(b)
\cr
&\text{iff}\quad \exists d,e,d',e'\ (\B(b,d,a) \and
\B(b,e,c) \and \B(b',d',a') \and \B(b',e',c') \and \cr
&\phantom{\text{iff}\quad \exists d,e,d',e'\ \ } \C bd \and \C be \and \s de)
&(c)
\cr
\angle abc \smallereq \,& \angle{a'}{b'}{c'}
\quad\text{iff}\quad \NOT\, \angle{a'}{b'}{c'} \smaller \angle abc
\cr
\angle abc \incong \,& \angle{a'}{b'}{c'} \cr
&\text{iff}\quad \forall d,e,d',e'\ (\B(b,d,a) \and
\B(b,e,c) \and \B(b',d',a') \and \B(b',e',c') \cr
&\phantom{\text{iff}\quad \forall d,e,d',e'\ } \imp \I bd \OR \I be \OR \I de)
&(d)
\cr
&\text{iff}\quad \forall d,e,d',e'\ (\B(b,d,a) \and
\B(b,e,c) \and \B(b',d',a') \and \B(b',e',c') \and \cr
&\phantom{\text{iff}\quad \forall d,e,d',e'\ \ } \C bd \and \C be \imp \I de)
&(e)
\cr
&\text{iff}\quad \exists d,e,d',e'\ (\B(b,d,a) \and
\B(b,e,c) \and \B(b',d',a') \and \B(b',e',c') \and \cr
&\phantom{\text{iff}\quad \exists d,e,d',e'\ \ } \C bd \and \C be \and \I de)
&(f)
\cr
\angle abc \cong \,& \angle{a'}{b'}{c'} \cr
&\text{iff}\quad \forall d,e,d',e'\ (\B(b,d,a) \and
\B(b,e,c) \and \B(b',d',a') \and \B(b',e',c') \and \cr
&\phantom{\text{iff}\quad \forall d,e,d',e'\ \ } \C bd \and \C be \imp \C de)
&(g)
\cr
&\text{iff}\quad \exists d,e,d',e'\ (\B(b,d,a) \and
\B(b,e,c) \and \B(b',d',a') \and \B(b',e',c') \and \cr
&\phantom{\text{iff}\quad \exists d,e,d',e'\ \ } \C bd \and \C be \and \C de)
&(h)\cr
}$$
for any angles $\angle abc$ and $\angle{a'}{b'}{c'}$.

\medskip\f
For the next two theorems we introduce a temporary abbreviation: for any points
$b,d,a,b',d',a'$,\kern-2.7pt
$$ A(b,d,a;b',d',a') \ \text{ means }\ \B(b,d,a) \and \B(b',d',a') \and \seg bd
\cong \seg{b'}{d'}. $$

\theorem 4.17. The definitions of $\smaller$ are equivalent, as are the
definitions of $\incong$ and $\cong$.

\indentedlayout{

\proof First we prove three lemmas, A, B and C.

Consider any points $b,d_1,d_2,e_1,e_2,a,c,b',d_1',d_2',e_1',e_2',a',c'$ such
that $A(b,d_1,a;b',d_1',a')$ and $A(b,d_2,a;b',d_2',a')$ and
$A(b,e_1,c;b',e_1',c')$ and $A(b,e_2,c;b',e_2',c')$.

\ind Suppose $\seg{d_1}{e_1} \shorter \seg{d_1'}{e_1'}$.

\iind By theorem~4.10(iv) $\seg{d_2}{e_1} \shorter \seg{d_2'}{e_1'}$,

\iind so by theorem~4.10(iv) again $\seg{d_2}{e_2} \shorter \seg{d_2'}{e_2'}$.

\ind This shows that $\seg{d_1}{e_1} \shorter \seg{d_1'}{e_1'} \imp
\seg{d_2}{e_2} \shorter \seg{d_2'}{e_2'}$.

This shows that $\forall b,d_1,d_2,e_1,e_2,a,c,b',d_1',d_2',e_1',e_2',a',c'\
(A(b,d_1,a;b',d_1',a') \and \newline A(b,d_2,a;b',d_2',a') \and
A(b,e_1,c;b',e_1',c') \and A(b,e_2,c;b',e_2',c') \imp (\seg{d_1}{e_1} \shorter
\seg{d_1'}{e_1'} \imp \seg{d_2}{e_2} \shorter \seg{d_2'}{e_2'}))$. (Lemma A)

Hence $\forall b,d_1,d_2,e_1,e_2,a,c,b',d_1',d_2',e_1',e_2',a',c'\
(A(b,d_1,a;b',d_1',a') \and A(b,d_2,a;b',d_2',a') \and A(b,e_1,c;b',e_1',c')
\and A(b,e_2,c;b',e_2',c') \imp (\seg{d_2}{e_2} \incong \seg{d_2'}{e_2'} \imp
\seg{d_1}{e_1} \incong \seg{d_1'}{e_1'}))$. (Lemma B)

Hence by contraposition $\forall
b,d_1,d_2,e_1,e_2,a,c,b',d_1',d_2',e_1',e_2',a',c'\ \newline
(A(b,d_1,a;b',d_1',a') \and A(b,d_2,a;b',d_2',a') \and A(b,e_1,c;b',e_1',c')
\and A(b,e_2,c;b',e_2',c') \imp (\seg{d_2}{e_2} \cong \seg{d_2'}{e_2'} \imp
\seg{d_1}{e_1} \cong \seg{d_1'}{e_1'}))$. (Lemma C)

We write $\angle abc \smaller_a \angle{a'}{b'}{c'}$ to mean that $\angle abc
\smaller \angle{a'}{b'}{c'}$ according to criterion~$(a)$; and similarly for
$\smaller_b,\smaller_c,\mathrel{\incong_d},\incong_e,\mathrel{\incong_f},\cong_g,\cong_h$.

Now consider any angles $\angle abc, \angle{a'}{b'}{c'}$ such that $\angle abc
\smaller_b \angle{a'}{b'}{c'}$.

\ind Thus $\forall d,e,d',e'\ (A(b,d,a;b',d',a') \and A(b,e,c;b',e',c') \imp \s
de)$.

\ind By theorem~4.11 choose points $d,d'$ such that $A(b,d,a;b',d',a')$,

\ind and choose points $e,e'$ such that $A(b,e,c;b',e',c')$.

\ind then by hypothesis $\s de$.

\ind Thus $\exists d,e,d',e'\ (A(b,d,a;b',d',a') \and A(b,e,c;b',e',c') \and
\s de)$,

\ind i.e., $\angle abc \smaller_c \angle{a'}{b'}{c'}$.

This shows that criterion~$(b)$ for $\smaller$ implies criterion~$(c)$.

Conversely, consider any angles $\angle abc, \angle{a'}{b'}{c'}$ such that
$\angle abc \smaller_c \angle{a'}{b'}{c'}$.

\ind Thus $\exists d,e,d',e'\ (A(b,d,a;b',d',a') \and A(b,e,c;b',e',c') \and \s
de)$,

\ind Choose such points $d,e,d',e'$.

\ind Consider any points $d_2,e_2,d_2',e_2'$ such that $A(b,d_2,a;b',d_2',a')$
and $A(b,e_2,c;b',e_2',c')$.

\iind Then by lemma~A $\s{d_2}{e_2}$.

\ind This shows that $\forall d_2,e_2,d_2',e_2'\ (A(b,d_2,a;b',d_2',a') \and
A(b,e_2,c;b',e_2',c') \imp \s{d_2}{e_2})$,

\ind i.e., $\angle abc \smaller_b \angle{a'}{b'}{c'}$.

This shows that criterion~$(c)$ for $\smaller$ implies criterion~$(b)$.

This shows the equivalence of criteria $(b)$ and $(c)$ for $\smaller$.

Similarly, using lemma~B in place of lemma~A, criteria~$(e)$ and $(f)$ for
$\incong$ are equivalent.

Similarly, using lemma~C in place of lemma~A, criteria~$(g)$ and $(h)$ for
$\cong$ are equivalent.

It is immediate that criterion~$(a)$ for $\smaller$ implies criterion~$(b)$.

Next, consider any angles $\angle abc, \angle{a'}{b'}{c'}$ such that $\angle abc
\smaller_c \angle{a'}{b'}{c'}$.

\ind Thus choose points $d,e,d',e'$ such that $A(b,d,a;b',d',a')$ and
$A(b,e,c;b',e',c')$ and $\s de$.

\ind Consider any points $f,g,f',g'$ such that $\B(b,f,a)$ and $\B(b,g,c)$ and
$\B(b',f',a')$ and $\B(b',g',c')$.

\iind By axiom~4.2 choose a point $f^*$ such that $\B(f^*,b,f)$ and $\seg bf
\cong \seg b{f^*}$,

\iind and by axiom~4.2 again choose a point $f^\dagger$ such that
$\B(f^*,b,f^\dagger)$ and $\seg b{f^\dagger} \cong \seg{b'}{f'}$.

\iind Then $d \sim_b f \sim_b f^\dagger$,

\iind so choose a point $h$ such that $\B(b,d,h)$ and $\B(b,f^\dagger,h)$.

\iind This gives $A(b,d,h;b',d',a')$ and $A(b,f^\dagger,h;b',f',a')$.

\iind Similarly (replacing $a \mapsto c$, $a' \mapsto c'$, $d \mapsto e$, $d'
\mapsto e'$, $f \mapsto g$, $f' \mapsto g'$), choose points $g^*,g^\dagger,i$
such that $\B(g^*,b,g)$, $\seg bg \cong \seg b{g^*}$, $\B(g^*,b,g^\dagger)$,
$A(b,e,i;b',e',c')$ and $A(b,g^\dagger,i;b',g',c')$.

\iind Since $\s de$, lemma~A gives $\seg{f^\dagger}{g^\dagger}
\shorter\seg{f'}{g'}$,

\iind so $\seg{f^\dagger}{g^\dagger} \shorter \seg f{g^\dagger} \OR
\seg f{g^\dagger} \shorter \seg fg \OR \s fg$,

\iind so by theorem~4.2(ii) $f^\dagger \apart f \OR g^\dagger \apart g \OR
\s fg$.~(1)

\iind Suppose $f^\dagger \apart f$.

\iiind Since $\B(f^*,b,f)$ and $\B(f^*,b,f^\dagger)$, we have
$\apart\!(f^*,f,f^\dagger)$,

\iiind so by axiom~4.3 $\seg b{f^\dagger} \incong \seg bf;\seg b{f^*} \OR
f^\dagger \out ff^*$,

\iiind and, since $\seg bf \cong \seg b{f^*}$ and $f^\dagger \in f^*b = ff^*$,
this gives $\seg b{f^\dagger} \incong \seg bf$,

\iiind and so $\I bf$.

\iind This shows that $f^\dagger \apart f \imp \I bf$.~(2)

\iind Similarly (replacing $f \mapsto g$, $f^* \mapsto g^*$ and $f' \mapsto
g'$), $g^\dagger \apart g \imp \I bg$.~(3)

\iind By (1), (2) and (3), $\I bf \OR \I bg \OR \s fg$.

\ind This shows that $\forall f,g,f',g'\ (\B(b,f,a) \and \B(b,g,c) \and
\B(b',f',a') \and \B(b',g',c') \imp \I bf \OR \I bg \OR \s fg)$,

\ind i.e., $\angle abc \smaller_a \angle{a'}{b'}{c'}$.

This shows that criterion~$(c)$ for $\smaller$ implies criterion~$(a)$.

We have shown $(a) \imp (b) \iff (c) \imp (a)$. Thus all three criteria for
$\smaller$ are equivalent.

Turning to the three criteria for $\incong$, it is immediate that $(d) \imp
(e)$.

Suppose $\angle abc \mathrel{\incong_f} \angle{a'}{b'}{c'}$.

\ind Choose points $d,e,d',e'$ such that $A(b,d,a;b',d',a')$ and
$A(b,e,c;b',e',c')$ and $\I de$.

\ind Then $\s de \OR \seg{d'}{e'} \shorter \seg de$.

\ind Suppose $\s de$.

\iind Then $\angle abc \smaller_c \angle{a'}{b'}{c'}$,

\iind So $\angle abc \smaller_a \angle{a'}{b'}{c'}$,

\iind which implies $\angle abc \mathrel{\incong_d} \angle{a'}{b'}{c'}$.

\ind This shows that $\s de \imp \angle abc \mathrel{\incong_d}
\angle{a'}{b'}{c'}$.

\ind Suppose $\seg{d'}{e'} \shorter \seg de$.

\iind Then $\angle{a'}{b'}{c'} \smaller_c \angle abc$,

\iind So $\angle{a'}{b'}{c'} \smaller_a \angle abc$,

\iind which implies $\angle abc \mathrel{\incong_d} \angle{a'}{b'}{c'}$.

\ind This shows that $\seg{d'}{e'} \shorter \seg de \imp \angle abc
\mathrel{\incong_d} \angle{a'}{b'}{c'} $.

\ind Thus in both cases $\angle abc \mathrel{\incong_d} \angle{a'}{b'}{c'}$.

This shows that criterion~$(f)$ for $\incong$ implies criterion~$(d)$.

We have shown $(d) \imp (e) \iff (f) \imp (d)$. Thus all three criteria for
$\incong$ are equivalent.

We have already shown that the two criteria $(g)$ and $(h)$ for $\cong$ are
equivalent. \qed }

\theorem 4.18.

\item{(i)} $(A,\cong,\incong,\smaller,\smallereq,\smaller)$ is a linearly
ordered set (where $A$ is the class of angles),

\item{(ii)} the relation $\smaller$ (on angles) respects apartness,

\item{(iii)} $\incong$ is a distinction relation on angles, and $\cong$ is its
negation.

\indentedlayout{

\proof

(i)

\under{$\forall\angle abc,\angle{a'}{b'}{c'}\ \NOT\, (\angle abc \smaller
\angle{a'}{b'}{c'} \and \angle{a'}{b'}{c'} \smaller \angle abc)$}

Consider any angles $\angle abc$ and $\angle{a'}{b'}{c'}$ such that $\angle abc
\smaller \angle{a'}{b'}{c'}$ and $\angle{a'}{b'}{c'} \smaller \angle abc$.

\ind By theorem~4.11 choose points $d,d'$ such that $A(b,d,a;b',d',a')$,

\ind and choose points $e,e'$ such that $A(b,e,c;b',e',c')$.

\ind Then $\s de$ and $\seg{d'}{e'} \shorter \seg de$,

\ind contrary to axiom~4.1.

This shows that $\forall\angle abc,\angle{a'}{b'}{c'}\ \NOT\,(\angle abc
\smaller \angle{a'}{b'}{c'} \and \angle{a'}{b'}{c'} \smaller \angle abc)$.

\medbreak

\under{$\forall\angle abc,\angle{a'}{b'}{c'},\angle{a''}{b''}{c''}\ (\angle
abc \smaller \angle{a''}{b''}{c''} \imp \angle abc \smaller \angle{a'}{b'}{c'}
\OR \angle{a'}{b'}{c'} \smaller \angle{a''}{b''}{c''})$}

Consider any angles $\angle abc$, $\angle{a'}{b'}{c'}$ and
$\angle{a''}{b''}{c''}$ such that $\angle abc \smaller \angle{a''}{b''}{c''}$.

\ind By theorem~4.11 choose points $d,d',d''$ such that $\B(b,d,a)$ and
$\B(b',d',a')$

\ind and $\B(b'',d'',a'')$ and $\C bd$ and $\seg{b'}{d'} \cong \seg{b''}{d''}$,

\ind and choose points $e,e',e''$ such that $\B(b,e,c)$ and $\B(b',e',c')$ and
$\B(b'',e'',c'')$ and $\C be$ and $\seg{b'}{e'} \cong \seg{b''}{e''}$.

\ind Then $\seg de \shorter \seg{d''}{e''}$,

\ind so by axiom~4.1 $\s de \OR \s{d'}{e'}$,

\ind so $\angle abc \smaller \angle{a'}{b'}{c'} \OR \angle{a'}{b'}{c'} \smaller
\angle{a''}{b''}{c''}$.

This shows that $\forall\angle abc,\angle{a'}{b'}{c'},\angle{a''}{b''}{c''}\
(\angle abc \smaller \angle{a''}{b''}{c''} \imp \angle abc \smaller
\angle{a'}{b'}{c'} \OR \angle{a'}{b'}{c'} \smaller \angle{a''}{b''}{c''})$.

\medbreak

\under{$\forall\angle abc,\angle{a'}{b'}{c'}\ (\angle abc \smallereq
\angle{a'}{b'}{c'} \iff \NOT\, \angle{a'}{b'}{c'} \smaller \angle abc)$}

This is given by definition.

\smallbreak

\under{$\forall\angle abc,\angle{a'}{b'}{c'}\ (\angle abc \incong
\angle{a'}{b'}{c'} \iff \angle abc \smaller \angle{a'}{b'}{c'} \OR
\angle{a'}{b'}{c'} \smaller \angle abc)$}

This follows immediately from definition~$(c)$ of $\smaller$ and
definition~$(f)$ of $\incong$.

\medbreak

\under{$\forall\angle abc,\angle{a'}{b'}{c'}\ (\angle abc \cong
\angle{a'}{b'}{c'} \iff \angle abc \smallereq \angle{a'}{b'}{c'} \and
\angle{a'}{b'}{c'} \smallereq \angle abc)$}

Consider any angles $\angle abc$ and $\angle{a'}{b'}{c'}$.

\ind Comparing definition~$(g)$ of $\cong$ with definition~$(f)$ of $\incong$,
$$\kern-5pt\eqalign{
\angle abc \cong \angle{a'}{b'}{c'}
&\iff \NOT\, \angle abc \incong \angle{a'}{b'}{c'}
\iff \NOT (\angle{a'}{b'}{c'} \smaller \angle abc
\OR \angle abc \smaller \angle{a'}{b'}{c'})
\cr&
\iff \NOT\,\angle{a'}{b'}{c'} \smaller \angle abc
\and \NOT\,\angle abc \smaller \angle{a'}{b'}{c'}
\cr&
\iff \angle abc \smallereq \angle{a'}{b'}{c'} \and
\angle{a'}{b'}{c'} \smallereq \angle abc.
}$$

This shows that $\forall\angle abc,\angle{a'}{b'}{c'}\ (\angle abc \cong
\angle{a'}{b'}{c'} \iff \angle abc \smallereq \angle{a'}{b'}{c'} \and
{\angle{a'}{b'}{c'} \smallereq \angle abc})$.

\smallbreak
This verifies the conditions for a linearly ordered set.

\medbreak

(ii) will be done after (iii).

\medbreak

(iii)

\under{$\forall\angle abc,\angle{a'}{b'}{c'}\ (\angle abc \incong
\angle{a'}{b'}{c'} \imp \angle abc \apart \angle{a'}{b'}{c'})$}

Consider any angles $\angle abc$ and $\angle{a'}{b'}{c'}$ such that $\angle abc
\incong \angle{a'}{b'}{c'}$.

\ind By definition $(c)$ of $\smaller$, choose points $d,e,d',e'$ such that
$A(b,d,a;b',d',a')$ and

\ind $A(b,e,c;b',e',c')$ and $\I de$.

\ind Then by theorem~4.2(i) $\seg de \apart \seg{d'}{e'}$,

\ind so $d \apart d' \OR e \apart e'$.

\ind Suppose $d \apart d'$.

\iind Then, since $\C bd$, theorem~4.14 gives $\halfline bd \apart
\halfline{b'}{d'}$.

\iind However, by theorem~2.61(xiv), $\halfline bd = \halfline ba$ and
$\halfline{b'}{d'} = \halfline{b'}{a'}$,

\iind so $\halfline ba \apart \halfline{b'}{a'}$.

\ind This shows that $d \apart d' \imp \halfline ba \apart
\halfline{b'}{a'}$.

\ind Similarly, $e \apart e' \imp \halfline bc \apart \halfline{b'}{c'}$.

\ind Combining the two cases, $\halfline ba \apart \halfline{b'}{a'} \OR
\halfline bc \apart \halfline{b'}{c'}$,

\ind i.e., $\angle abc \apart \angle{a'}{b'}{c'}$.

This shows that $\forall\angle abc,\angle{a'}{b'}{c'}\ (\angle abc \incong
\angle{a'}{b'}{c'} \imp \angle abc \apart \angle{a'}{b'}{c'})$.

\medbreak

\under{$\forall\angle abc,\angle{a'}{b'}{c'}\ (\angle abc \incong
\angle{a'}{b'}{c'} \imp \angle{a'}{b'}{c'} \incong \angle abc)$}

This holds in any linearly ordered set.

\medbreak

\under{$\forall\angle abc,\angle{a'}{b'}{c'},\angle{a''}{b''}{c''}\ (\angle
abc \incong \angle{a'}{b'}{c'} \imp \angle abc \incong \angle{a''}{b''}{c''} \OR
\angle{a''}{b''}{c''} \incong \angle{a'}{b'}{c'})$}

This holds in any linearly ordered set.

\medbreak

Thus $\incong$ is a distinction relation on angles.

\medbreak

\under{$\forall\angle abc,\angle{a'}{b'}{c'}\ (\NOT\, \angle abc \incong
\angle{a'}{b'}{c'} \iff \angle abc \cong \angle{a'}{b'}{c'})$}

This holds in any linearly ordered set.

\medbreak

(ii)

\under{$\forall\angle abc,\angle{a'}{b'}{c'},\angle{a''}{b''}{c''}\ ( \angle
abc \smaller \angle{a'}{b'}{c'} \imp \angle abc \apart \angle{a''}{b''}{c''} \OR
\angle{a''}{b''}{c''} \smaller \angle{a'}{b'}{c'})$}

Consider any angles $\angle abc$, $\angle{a'}{b'}{c'}$ and
$\angle{a''}{b''}{c''}$ such that $\angle abc \smaller \angle{a'}{b'}{c'}$.

\ind By part~(i), $\angle abc \smaller \angle{a''}{b''}{c''} \OR
\angle{a''}{b''}{c''} \smaller \angle{a'}{b'}{c'}$,

\ind while parts~(i,iii) give $\angle abc \smaller \angle{a''}{b''}{c''} \imp
\angle abc \incong \angle{a''}{b''}{c''} \imp
\angle abc \apart \angle{a''}{b''}{c''}$.

\ind Hence $\angle abc \apart \angle{a''}{b''}{c''} \OR \angle{a''}{b''}{c''}
\smaller \angle{a'}{b'}{c'}$.

This shows that $\forall\angle abc,\angle{a'}{b'}{c'},\angle{a''}{b''}{c''}\ (
\angle abc \smaller \angle{a'}{b'}{c'} \imp \angle abc \apart
\angle{a''}{b''}{c''} \OR \newline \angle{a''}{b''}{c''} \smaller
\angle{a'}{b'}{c'})$.

\medbreak

\under{$\forall\angle abc,\angle{a'}{b'}{c'},\angle{a''}{b''}{c''}\ ( \angle
abc \smaller \angle{a'}{b'}{c'} \imp \angle abc \smaller \angle{a''}{b''}{c''}
\OR \angle{a''}{b''}{c''} \apart \angle{a'}{b'}{c'})$}

This is proved similarly. \qed }

\theorem 4.19.

\item{(i)} $\forall\angle abc\ \angle abc \cong \angle cba$

\item{(ii)} $\forall\angle abc\ \forall a'\!\!\apart\! b\ (\angle abc
\smaller \angle{a'}bc \imp a \apart a')$

\item{(iii)} $\forall\angle abc\ \forall b'\!\!\apart\! a,c\ (\angle abc
\smaller \angle a{b'}c \imp b \apart b')$

\item{(iv)} $\forall\angle abc,\angle def\ \forall a'\!\!\apart\! b\ (\angle abc
\smaller \angle def \imp a \apart a' \OR \angle{a'}bc \smaller \angle def)$

\item{(v)} $\forall\angle abc,\angle def\ \forall d'\!\!\apart\! e\ (\angle abc
\smaller \angle def \imp \angle abc \smaller \angle{d'}ef \OR d' \apart d)$

\item{(vi)} $\forall\angle abc,\angle def\ \forall b'\!\!\apart\! a,c\ (\angle
abc \smaller \angle def \imp b \apart b' \OR \angle a{b'}c \smaller \angle def)$

\item{(vii)} $\forall\angle abc,\angle def\ \forall e'\!\!\apart\! d,f\ (\angle
abc \smaller \angle def \imp \angle abc \smaller \angle d{e'}f \OR e' \apart e)$

\indentedlayout{

\proof

(i)

Consider any angle $\angle abc$.

\ind By theorem~4.11 choose points $d,e$ such that $\B(b,d,a)$ and
$\B(b,e,c)$ and $\seg bd \cong \seg be$.

\ind By theorem~2.38(iv) $\seg de = \seg ed$,

\ind so by theorem~4.2(i) $\seg de \cong \seg ed$.

\ind Then, taking $d'$ as $e$ and $e'$ as $d$ in definition $(h)$ of $\cong$ for
angles, $\angle abc \cong \angle cba$.

This shows that $\forall\angle abc\ \angle abc \cong \angle cba$.

\medbreak

(ii)

Consider any angle $\angle abc$ and any point $a'$ such that $a' \apart b$ and
$\angle abc \smaller \angle{a'}bc$.

\ind By theorem~4.18(iii) $\angle abc \apart \angle{a'}bc$,

\ind so, by definition of $\apart$ for angles, $\halfline ba \apart \halfline
b{a'}$,

\ind so, by definition of $\apart$ for halflines, $a \out \halfline b{a'}$,

\ind so by theorem~2.61(viii) $a \out \seg b{a'}$,

\ind so by theorem~2.40(iv) $a \apart a'$.

This shows that $\forall\angle abc\ \forall a'\!\!\apart\! b\ (\angle abc
\smaller \angle{a'}bc \imp a \apart a')$.

\medbreak

(iii)

Consider any angle $\angle abc$ and any point $b'$ such that $b' \apart a,c$ and
$\angle abc \smaller \angle a{b'}c$.

\ind By theorem~4.18(iii) $\angle abc \apart \angle a{b'}c$,

\ind so, by definition of $\apart$ for angles, $\halfline ba \apart
\halfline{b'}a \OR \halfline bc \apart \halfline{b'}c$,

\ind so, by definition of $\apart$ for halflines, $b \apart b' \OR b \out
\halfline{b'}a \OR b \out \halfline{b'}c$,

\ind so by theorem~2.61(viii) $b \apart b' \OR b \out \seg{b'}a \OR b \out
\seg{b'}c$,

\ind so by theorem~2.40(iv) $b \apart b'$.

This shows that $\forall\angle abc\ \forall b'\!\!\apart\! a,c\ (\angle abc
\smaller \angle a{b'}c \imp b \apart b')$.

\medbreak

(iv)

Consider any angles $\angle abc,\angle def$ and any point $a'$ such that $a'
\apart b$ and $\angle abc \smaller \angle def$.

\ind By theorem~4.18(i), $\angle abc \smaller \angle{a'}bc \OR \angle{a'}bc
\smaller \angle def$,

\ind so by part~(ii) $a \apart a' \OR \angle{a'}bc \smaller \angle def$.

This shows that $\forall\angle abc,\angle def\ \forall a'\!\!\apart\! b\ (\angle
abc \smaller \angle def \imp a \apart a' \OR \angle{a'}bc \smaller \angle def)$.

\medbreak

(v)

Consider any angles $\angle abc,\angle def$ and any point $d'$ such that $d'
\apart e$ and $\angle abc \smaller \angle def$.

\ind By theorem~4.18(i), $\angle abc \smaller \angle{d'}ef \OR \angle{d'}ef
\smaller \angle def$,

\ind so by part~(ii) $\angle abc \smaller \angle{d'}ef \OR d' \apart d$.

This shows that $\forall\angle abc,\angle def\ \forall d'\!\!\apart\! e\ (\angle
abc \smaller \angle def \imp \angle abc \smaller \angle{d'}ef \OR d' \apart d)$.

\medbreak

(vi)

Consider any angles $\angle abc,\angle def$ and any point $b'$ such that $b'
\apart a,c$ and $\angle abc \smaller \angle def$.

\ind By theorem~4.18(i) $\angle abc \smaller \angle a{b'}c \OR \angle a{b'}c
\smaller \angle def$,

\ind so by part~(iii) $b \apart b' \OR \angle a{b'}c \smaller \angle def$.

This shows that $\forall\angle abc,\angle def\ \forall b'\!\!\apart\! a,c\
(\angle abc \smaller \angle def \imp b \apart b' \OR \angle a{b'}c \smaller
\angle def)$.

\medbreak

(vii)

Consider any angles $\angle abc,\angle def$ such that $e' \apart d,f$ and
$\angle abc \smaller \angle def$.

\ind By theorem~4.18(i) $\angle abc \smaller \angle d{e'}f \OR \angle d{e'}f
\smaller \angle def$,

\ind so by part~(iii) $\angle abc \smaller \angle d{e'}f \OR e' \apart e$.

This shows that $\forall\angle abc,\angle def\ \forall e'\!\!\apart\! d,f\
(\angle abc \smaller \angle def \imp \angle abc \smaller \angle d{e'}f \OR e'
\apart e)$. \qed }

\medbreak\f
The minimum possible angle is $0^\circ$. This is called a \i{null} angle.

\defn A \i{null} angle is one of the form $\angle aba$. A \i{positive} angle
is one that is greater than a null angle.

\theorem 4.20. (Null and positive angles)

\item{(i)} $\forall^\# a,b\ \forall\angle cde\ \ \angle aba \smallereq \angle
cde$

\item{(ii)} $\forall^\# a,b\ \forall^\# c,d\ \ \angle aba \cong \angle cdc$

\item{(iii)} $\forall^\text{cl} a,b,c\ \angle aba \smaller \angle abc$

\item{(iv)} $\forall\angle abc\ (\halfline ba\apart \halfline bc \iff \angle
aba \smaller \angle abc)$

\item{(v)} $\forall^\# a,b\ \forall\angle cde\ (\halfline dc \apart \halfline
de \iff \angle aba \smaller \angle cde)$

\item{(vi)} $\forall\angle abc,\angle def\ (\angle abc \smaller \angle def \imp
\halfline ed \apart \halfline ef)$

\item{(vii)} $\forall\angle abc,\angle def\ (\halfline ed \apart \halfline ef
\imp \halfline ba \apart \halfline bc \OR \angle abc \smaller \angle def)$

\item{(viii)} $\forall a,b,c,a',b',c'\ (b \sim_a c \and a' \apart b',c' \and
\angle bac \cong \angle{b'}{a'}{c'} \imp b' \sim_{a'} c')$

\indentedlayout{

\proof

(i)

Consider any points $a,b$ such that $a \apart b$, and any angle $\angle cde$.

\ind By theorem~4.11 choose points $f,g,h$ such that $\B(b,f,a)$ and
$\B(d,g,c)$ and $\B(d,h,e)$ and $\seg bf \cong \seg dg \cong \seg dh$.

\ind Suppose $\angle cde \smaller \angle aba$.

\iind Then $\seg gh \shorter \seg ff$,

\iind contrary to theorem~4.4(ii).

\ind This shows that $\angle aba \smallereq \angle cde$.

This shows that $\forall^\# a,b\ \forall\angle cde\ \ \angle aba \smallereq
\angle cde$.

\medbreak

(ii)

Consider any points $a,b,c,d$ such that $a \apart b$ and $c \apart d$.

\ind By part~(i) $\angle aba \smallereq \angle cdc$ and $\angle cdc
\smallereq \angle aba$,

\ind so $\angle aba \cong \angle cdc$.

This shows that $\forall^\# a,b\ \forall^\# c,d\ \ \angle aba \cong \angle cdc$.

\medbreak

(iii)

Consider any contralinear points $a,b,c$.

\ind Then $b \apart a,c$,

\ind so by theorem~4.11 choose points $d,e$ such that $\B(b,d,a)$ and
$\B(b,e,c)$ and $\seg bd \cong \seg be$.

\ind Now, $c \out ab = bd$, so $d \out bc = be$, so $d \apart e$,

\ind so by theorem~4.4(iv) $\seg dd \shorter \seg de$,

\ind so $\angle aba \smaller \angle abc$.

This shows that $\forall^\text{cl} a,b,c\ \angle aba \smaller \angle abc$.

\medbreak

(iv)

Consider any angle $\angle abc$.

\ind By theorem~4.11 choose points $d,e$ such that $\B(b,d,a)$ and
$\B(b,e,c)$ and $\seg bd \cong \seg be$.

\ind Using theorem~4.4(iv), $\angle aba \smaller \angle abc \iff \seg dd
\shorter \seg de \iff d \apart e$.~(1)

\ind Since $\B(b,d,a)$ theorem~2.23(iii) gives $d \sim_b a$, so by
theorem~2.61(x) $\halfline bd = \halfline ba$,

\ind and since $\B(b,e,c)$ theorem~2.23(iii) gives $e \sim_b c$, so by
theorem~2.61(x) $\halfline be = \halfline bc$,

\ind so $\halfline ba \apart \halfline bc \iff \halfline bd \apart \halfline
be$.~(2)

\ind Suppose $\halfline bd \apart \halfline be$.

\iind Then $d \out \halfline be$,

\iind so by theorem~2.61(viii) $d \out \seg be$,

\iind so by theorem~2.40(iv) $d \apart e$.

\ind This shows that $\halfline bd \apart \halfline be \imp d \apart e$.~(3)

\ind Conversely, by theorem~4.14, $d \apart e \imp \halfline bd \apart
\halfline be$.~(4)

\ind By (2), (3), (4) and (1), $\halfline ba \apart \halfline bc \iff \halfline
bd \apart \halfline be \iff d \apart e \iff \angle aba \smaller \angle abc$.

This shows that $\forall\angle abc\ (\halfline ba \apart \halfline bc \iff
\angle aba \smaller \angle abc)$.

\medbreak

(v)

Consider any points $a,b$ such that $a \apart b$, and any angle $\angle cde$.

\ind By part~(ii) $\angle aba \cong \angle cdc$,

\ind so by part~(iv) $\halfline dc \apart \halfline de \iff \angle cdc
\smaller \angle cde \iff \angle aba \smaller \angle cde$.

This shows that $\forall^\# a,b\ \forall\angle cde\ (\halfline dc \apart
\halfline de \iff \angle aba \smaller \angle cde)$.

\medbreak

(vi)

Consider any angles $\angle abc,\angle def$ such that $\angle abc \smaller
\angle def$.

\ind Then $\angle abc \smaller \angle ded \OR \angle ded \smaller \angle def$.

\ind By part~(i) gives $\angle ded \smallereq \angle abc$,

\ind so in fact $\angle ded \smaller \angle def$,

\ind so by part~(iv) $\halfline ed \apart \halfline ef$.

This shows that $\forall\angle abc,\angle def\ (\angle abc \smaller \angle def
\imp \halfline ed \apart \halfline ef)$.

\medbreak

(vii)

Consider any angles $\angle abc,\angle def$ such that $\halfline ed \apart
\halfline ef$.

\ind By part~(v) $\angle aba \smaller \angle def$,

\ind so $\angle aba \smaller \angle abc \OR \angle abc \smaller \angle def$,

\ind so by part~(iv) $\halfline ba \apart \halfline bc \OR \angle abc \smaller
\angle def$.

This shows that $\forall\angle abc,\angle def\ (\halfline ed \apart \halfline ef
\imp \halfline ba \apart \halfline bc \OR \angle abc \smaller \angle def)$.

\medbreak

(viii)

Consider any points $a,b,c,a',b',c'$ such that $b \sim_a c$ and $a' \apart
b',c'$ and $\angle bac \cong \angle{b'}{a'}{c'}$.

\ind By theorem~4.11 choose points $d,e,d',e'$ such that $\B(a,d,b)$ and
$\B(a,e,c)$ and $\B(a',d',b')$ and $\B(a',e',c')$ and $\seg ad \cong \seg ae
\cong \seg{a'}{d'} \cong \seg{a'}{e'}$.

\ind Then $d \sim_a b \sim_a c \sim_a e$,

\ind so by theorem~4.3(iv) $d=e$.

\ind Since $\angle bac \cong \angle{b'}{a'}{c'}$ we have $\C de$,

\ind so by theorem~4.4(iv) $d' = e'$.

\ind Since $\B(a',d',b')$ and $\B(a',d',c')$ we have $b' \sim_{a'} c'$.

This shows that $\forall a,b,c,a',b',c'\ (b \sim_a c \and a' \apart b',c' \and
\angle bac \cong \angle{b'}{a'}{c'} \imp b' \sim_{a'} c')$. \qed }

\medbreak\f
The maximum possible angle is $180^\circ$. This is called a \i{full} angle.

\defn A \i{full} angle is one of the form $\angle ab{a^*}$, where
$\B(a,b,a^*)$.

\theorem 4.21. (Full angles)

\item{(i)} $\forall a,b,a^*\ \forall\angle cde\ (\B(a,b,a^*) \imp \angle cde
\smallereq \angle ab{a^*})$

\item{(ii)} $\forall a,b,a^*,c,d,c^*\ (\B(a,b,a^*) \and \B(c,d,c^*) \imp
\angle ab{a^*} \cong \angle cd{c^*})$

\item{(iii)} $\forall a,b,a^*,c\ (\B(a,b,a^*) \and b \apart c \imp (\halfline bc
\apart \halfline b{a^*} \iff \angle abc \smaller \angle aba^*))$

\item{(iv)} $\forall a,b,a^*,c,d,c^*,e\ (\B(a,b,a^*) \and \B(c,d,c^*) \and d
\apart e \imp (\halfline de \apart \halfline d{c^*} \iff \angle cde \smaller
\angle aba^*))$

\item{(v)} $\forall\angle abc,\angle def\ \forall a^*\ (\B(a,b,a^*) \and
\angle abc \smaller \angle def \imp \halfline bc \apart \halfline b{a^*})$

\item{(vi)} $\forall\angle abc,\angle def\ \forall a^*,d^*\
(\B(a,b,a^*) \and \B(d,e,d^*) \and \halfline bc \apart \halfline b{a^*} \imp
\angle abc \smaller \angle def \OR \halfline ef \apart \halfline e{d^*})$

\item{(vii)} $\forall a,b,c,a',b',c'\ (\B(b,a,c) \and a' \apart b',c' \and
\angle bac \cong \angle{b'}{a'}{c'} \imp \B(b',a',c'))$

\item{(viii)} $\forall a,a^*,b,c\ (\B(a,b,a^*) \and b \apart c \imp (\angle aba
\smaller \angle abc \smaller \angle ab{a^*} \iff c \out ab))$

\indentedlayout{

\proof

(i)

Consider any points $a,b,a^*$ and any angle $\angle cde$ such that
$\B(a,b,a^*)$.

\ind By theorem~4.11 choose points $f,g$ such that $\B(a,f,b)$ and
$\B(c,g,d)$ and $\seg bf \cong \seg dg$,

\ind and choose points $f^*,h$ such that $\B(b,f^*,a^*)$ and $\B(d,h,e)$ and
$\seg b{f^*} \cong \seg dh$.

\ind Then $\B_4(a,f,b,a^*)$, so $\B(f,b,a^*)$,

\ind so $\B_4(f,b,f^*,a^*)$, so $\B(f,b,f^*)$,

\ind and hence by theorem~2.40(ix) $b \in \seg f{f^*}$.

\ind Suppose $\angle ab{a^*} \smaller \angle cde$.

\iind Then $\seg f{f^*} \shorter \seg gh$,

\iind so by theorem~4.7(i) $b \out \seg f{f^*} \OR \seg fb \shorter \seg gd \OR
\seg b{f^*} \shorter \seg dh$,

\iind but all three disjuncts are false.

\ind This shows that $\angle cde \smallereq \angle ab{a^*}$.

This shows that $\forall a,b,a^*\ \forall\angle cde\ (\B(a,b,a^*) \imp \angle
cde \smallereq \angle ab{a^*})$.

\medbreak

(ii)

Consider any points $a,b,a^*,c,d,c^*$ such that $\B(a,b,a^*)$ and $\B(c,d,c^*)$.

\ind By part~(i), $\angle ab{a^*} \smallereq \angle cd{c^*}$ and $\angle
cd{c^*} \smallereq \angle ab{a^*}$,

\ind so $\angle ab{a^*} \cong \angle cd{c^*}$.

This shows that $\forall a,b,a^*,c,d,c^*\ (\B(a,b,a^*) \and \B(c,d,c^*) \imp
\angle ab{a^*} \cong \angle cd{c^*})$.

\medbreak

(iii)

Consider any points $a,b,a^*,c$ such that $\B(a,b,a^*)$ and $b \apart c$.

\ind Suppose $\halfline bc \apart \halfline b{a^*}$.

\iind Choose a point $d$ such that $\B(a,d,b)$.

\iind By theorem~4.11 choose points $d^*,e$ such that $\B(b,d^*,a^*)$ and
$\B(b,e,c)$ and $\seg b{d^*} \cong \seg be$.

\iind Then $\B_4(a,d,b,a^*)$, so $\B(d,b,a^*)$,

\iind so $\B_4(d,b,d^*,a^*)$, so $\B(d,b,d^*)$.

\iind By theorem~2.23(iii) $d^* \sim_b a^*$ and $e \sim_b c$,

\iind so by theorem~2.61(x) $\halfline b{d^*} = \halfline b{a^*} \apart
\halfline bc = \halfline be$,

\iind so by theorem~2.61(vii) $d^* \apart e$,

\iind so by theorem~4.4(i) $\seg{d^*}{d^*} \shorter \seg{d^*}e$.

\iind An instance of axiom~4.7 is

\iind $\B(d^*,b,d) \and \B(d^*,b,d) \and \seg{d^*}{d^*} \shorter \seg{d^*}e
\imp \seg{d^*}b \incong \seg{d^*}b \OR \seg bd \incong \seg bd \OR \seg
b{d^*} \shorter \seg be \OR \seg d{d^*} \longer \seg de$,

\iind and applying it gives $\seg d{d^*} \longer \seg de$,

\iind and hence $\angle abc \smaller \angle aba^*$.

\ind This shows that $\halfline bc \apart \halfline b{a^*} \imp \angle abc
\smaller \angle aba^*$.

\ind Conversely, suppose $\angle abc \smaller \angle aba^*$.

\iind By theorem~4.18(iii) $\angle abc \apart \angle ab{a^*}$,

\iind so, by definition of $\apart$ for angles, $\halfline bc \apart \halfline
b{a^*}$.

\ind This shows that $\angle abc \smaller \angle aba^* \imp \halfline bc \apart
\halfline b{a^*}$.

\ind Thus $\halfline bc \apart \halfline b{a^*} \iff \angle abc
\smaller \angle aba^*$.

This shows that $\forall a,b,a^*,c\ (\B(a,b,a^*) \and b \apart c \imp (\halfline
bc \apart \halfline b{a^*} \iff \angle abc \smaller \angle aba^*))$.

\medbreak

(iv)

Consider any points $a,b,a^*,c,d,c^*,e$ such that $\B(a,b,a^*)$ and
$\B(c,d,c^*)$ and $d \apart e$.

\ind By part~(ii) $\angle cd{c^*} \cong \angle ab{a^*}$,

\ind so by part~(iii) $\halfline de \apart \halfline d{c^*} \iff \angle cde
\smaller \angle cd{c^*} \iff \angle cde \smaller \angle aba^*$.

This shows that $\forall a,b,a^*,c,d,c^*,e\ (\B(a,b,a^*) \and \B(c,d,c^*) \and d
\apart e \imp (\halfline de \apart \halfline d{c^*} \iff \angle cde \smaller
\angle aba^*))$.

\medbreak

(v)

Consider any angles $\angle abc,\angle def$ and any point $a^*$ such that
$\B(a,b,a^*)$ and $\angle abc \smaller \angle def$.

\ind Then $\angle abc \smaller \angle ab{a^*} \OR \angle ab{a^*} \smaller
\angle def$.

\ind But part~(i) gives $\angle def \smallereq \angle ab{a^*}$,

\ind so by part~(iii) $\halfline bc \apart \halfline b{a^*}$.

This shows that $\forall\angle abc,\angle def\ \forall a^*\ (\B(a,b,a^*) \and
\angle abc \smaller \angle def \imp \halfline bc \apart \halfline b{a^*})$.

\medbreak

(vi)

Consider any angles $\angle abc,\angle def$ and any points $a^*,d^*$ such that
$\B(a,b,a^*)$ and $\B(d,e,d^*)$ and $\halfline bc \apart \halfline b{a^*}$.

\ind By part~(iv) $\angle abc \smaller \angle de{d^*}$,

\ind so $\angle abc \smaller \angle def \OR \angle def \smaller \angle de{d^*}$,

\ind so by part~(iii) $\angle abc \smaller \angle def \OR \halfline ef \apart
\halfline e{d^*}$.

This shows that $\forall\angle abc,\angle def\ \forall a^*,d^*\ (\B(a,b,a^*)
\and \B(d,e,d^*) \and \halfline bc \apart \halfline b{a^*} \imp \angle abc
\smaller \angle def \OR {\halfline ef \apart \halfline e{d^*}})$.

\medbreak

(vii)

Consider any points $a,b,c,a',b',c'$ such that $\B(b,a,c)$ and $a' \apart b',c'$
and $\angle bac \cong \angle{b'}{a'}{c'}$.

\ind By theorem~4.11 choose points $b^*,b^\dagger$ such that $\B(a,b^*,b)$ and
$\B(a',b^\dagger,b')$ and $\seg a{b^*} \cong \seg{a'}{b^\dagger}$,

\ind and choose points $c^*,c^\dagger$ such that $\B(a,c^*,c)$ and
$\B(a',c^\dagger,c')$ and $\seg a{c^*} \cong \seg{a'}{c^\dagger}$.

\ind Since $\B(b,a,c)$ and $\B(b,b^*,a)$, we have $\B_4(b,b^*,a,c)$, so
$\B(b^*,a,c)$,

\ind so, since $\B(a,c^*,c)$, this gives $\B_4(b^*,a,c^*,c)$, so
$\B(b^*,a,c^*)$.

\ind Since $\angle bac \cong \angle{b'}{a'}{c'}$ we have $\seg{b^*}{c^*} \cong
\seg{b^\dagger}{c^\dagger}$,

\ind so by theorem~4.7(v) $\B(b^\dagger,a',c^\dagger)$,

\ind so, since $\B(b',b^\dagger,a')$, this gives
$\B_4(b',b^\dagger,a',c^\dagger)$, so $\B(b',a',c^\dagger)$,

\ind so, since $\B(a',c^\dagger,c')$, this gives $\B_4(b',a',c^\dagger,c')$, so
$\B(b',a',c')$.

This shows that $\forall a,b,c,a',b',c'\ (\B(b,a,c) \and a' \apart b',c' \and
\angle bac \cong \angle{b'}{a'}{c'} \imp \B(b',a',c'))$.

\medskip

(viii)

Consider any points $a,a^*,b,c$ such that $\B(a,b,a^*)$ and $b \apart c$.

\ind By theorem~4.11 choose points $d,e,f$ such that $\B(b,d,a)$ and
$\B(b,e,a^*)$ and $\B(b,f,c)$ and $\seg bd \cong \seg be \cong \seg bf$.

\ind Suppose $\angle aba \smaller \angle abc \smaller \angle ab{a^*}$.

\iind Then $\seg dd \shorter \seg df \shorter \seg de$,

\iind so by theorem~4.2(ii) $\apart\!(d,e,f)$,

\iind so by axiom~4.3 $f \out de = ab$,

\iind so $a \out bf = bc$,

\iind so $c \out ab$.

\ind This shows that $\angle aba \smaller \angle abc \smaller \angle ab{a^*}
\imp c \out ab$.

\ind Conversely, suppose $c \out ab$.

\iind Then $c \out ab = bd$,

\iind so $d \out bc = bf$,

\iind so $d \apart f$ and $d,b,f$ are contralinear.

\iind By theorem~4.4(iv) $\seg dd \shorter \seg df$,

\iind so $\angle aba \smaller \angle abc$.

\iind Now, $\B_4(a,b,e,a^*)$, so $\B(a,b,e)$,

\iind so $\B_4(a,d,b,e)$, so $\B(d,b,e)$.

\iind Theorem~4.7(iv) says $\B(d,b,e) \and d,b,f \cl \imp \seg db \shorter
\seg db \OR \seg be \shorter \seg bf \OR \seg de \longer \seg df$,

\iind so $\seg df \shorter \seg de$,

\iind so $\angle abc \smaller \angle ab{a^*}$.

\ind This shows that $c \out ab \imp \angle aba \smaller \angle abc \smaller
\angle ab{a^*}$.

This shows that $\forall a,a^*,b,c\ (\B(a,b,a^*) \and b \apart c \imp (\angle
aba \smaller \angle abc \smaller \angle ab{a^*} \iff c \out ab))$. \qed }

\theorem 4.22.
$$\eqalign{
\forall a,b,c,a',b',c'\ (&a,b,c \cl \and a' \apart b',c' \imp \cr
&\angle bac \incong \angle{b'}{a'}{c'} \OR a',b',c' \cl)
}$$

\indentedlayout{

\proof

Consider any points $a,b,c,a',b',c'$ such that $a,b,c$ are contralinear and $a'
\apart b',c'$.

\ind By theorem~4.11 choose points $b^*,b^\dagger$ such that $\B(a,b^*,b)$ and
$\B(a',b^\dagger,b')$ and $\seg a{b^*} \cong \seg{a'}{b^\dagger}$,

\ind and choose points $c^*,c^\dagger$ such that $\B(a,c^*,c)$ and
$\B(a',c^\dagger,c')$ and $\seg a{c^*} \cong \seg{a'}{c^\dagger}$.

\ind Then $b \out ac=ac^*$, so $c^* \out ab=ab^*$, so $a,b^*,c^*$ are
contralinear,

\ind so by theorem~4.16 $\seg{b^*}{c^*} \incong \seg{b^\dagger}{c^\dagger} \OR
a',b^\dagger,c^\dagger \cl$.

\ind If $\seg{b^*}{c^*} \incong \seg{b^\dagger}{c^\dagger}$ then $\angle bac
\incong \angle{b'}{a'}{c'}$.

\ind If $a',b^\dagger,c^\dagger \cl$ then $b^\dagger \out a'c^\dagger = a'c'$,
so $c' \out a'b^\dagger = a'b'$, so $a',b',c' \cl$.

\ind Hence $\angle bac \incong \angle{b'}{a'}{c'} \OR a',b',c' \cl$.

This shows that $\forall a,b,c,a',b',c'\ (a,b,c \cl \and a' \apart b',c' \imp
\angle bac \incong \angle{b'}{a'}{c'} \OR a',b',c' \cl)$. \qed }

\defn The \i{difference} and \i{congruence} relations between triangles are
defined by
$$\eqalign{
\triangle abc \incong \triangle{a'}{b'}{c'} &\quad\text{iff}\quad
\I ab \OR \I bc \OR \I ac \cr
\triangle abc \cong \triangle{a'}{b'}{c'} &\quad\text{iff}\quad
\C ab \and \C bc \and \C ac.
}$$

\theorem 4.23. $\forall^\text{cl} a,b,c\ \forall^\text{cl} a',b^*,c^*\
\exists! b',c'\ (b' \sim_{a'} b^* \and c' \sim_{a'b^*,a'b^*c^*} c^* \and
\triangle abc \cong \triangle{a'}{b'}{c'})$

\indentedlayout{

\proof

Consider any contralinear points $a,b,c$ and any contralinear points
$a',b^*,c^*$.

\ind By theorem~4.3(iv) choose the point $b'$ such that $b' \sim_{a'} b^*$ and
$\seg{a'}{b'} \cong \seg ab$.

\ind Then $a'b' = a'b^*$ and $c^* \out a'b^* = a'b'$, so $a'b'c^* = a'b^*c^*$.

\ind By theorem~4.15(iv) choose the point $c'$ such that $c'
\sim_{a'b',a'b'c^*} c^*$ and $\C ac$ and $\C bc$.

\ind Then $c' \sim_{a'b^*,a'b^*c^*} c^*$.

\ind Thus $\exists b',c'\ (b' \sim_{a'} b^* \and c' \sim_{a'b^*,a'b^*c^*} c^*
\and \triangle abc \cong \triangle{a'}{b'}{c'})$.

\ind For uniqueness, consider any points $b'',c''$ such that
$b'' \sim_{a'} b^*$ and $c'' \sim_{a'b^*,a'b^*c^*} c^*$ and $\triangle abc \cong
\triangle{a'}{b''}{c''}$.

\iind By the uniqueness part of theorem~4.3(iv), $b'' = b'$.

\iind Hence $c'' \sim_{a'b',a'b'c^*} c^*$ and $\seg ac \cong \seg{a'}{c''}$ and
$\seg bc \cong \seg{b''}{c''} = \seg{b'}{c''}$,

\iind so by the uniqueness part of theorem~4.15(iv) $c'' = c'$.

\ind This shows that $\forall b'',c''\ (b'' \sim_{a'} b^* \and
c'' \sim_{a'b^*,a'b^*c^*} c^* \and \triangle abc \cong \triangle{a'}{b''}{c''}
\imp b'' = b' \and c'' = c')$.

This shows that $\forall^\text{cl} a,b,c\ \forall^\text{cl} a',b^*,c^*\ \exists!
b',c'\ (b' \sim_{a'} b^* \and c' \sim_{a'b^*,a'b^*c^*} c^* \and \triangle abc
\cong \triangle{a'}{b'}{c'})$. \qed }

\theorem 4.24. (Side-side-side)

\item{(i)} $\forall\angle abc,\angle{a'}{b'}{c'}\ (\angle abc \smaller
\angle{a'}{b'}{c'} \imp \I ab \OR \I bc \OR \s ac)$

\item{(ii)} $\forall\angle abc,\angle{a'}{b'}{c'}\ (\triangle abc \cong
\triangle{a'}{b'}{c'} \imp \angle abc \cong \angle{a'}{b'}{c'})$

\indentedlayout{

\proof

(i)

Consider any angles $\angle abc$ and $\angle{a'}{b'}{c'}$ such that $\angle abc
\smaller \angle{a'}{b'}{c'}$.

\ind Choose a point $a^*$ such that $\B(b,a,a^*)$ and a point $c^*$ such that
$\B(b,c,c^*)$.

\ind Choose a point $a^\dagger$ such that $\B(b',a',a^\dagger)$, and a
point $c^\dagger$ such that $\B(b',c',c^\dagger)$.

\ind By theorem~2.62(iv), $\angle{a^*}b{c^*} = \angle ab{c^*} = \angle
abc \smaller \angle{a'}{b'}{c'} = \angle{a'}{b'}{c^\dagger} =
\angle{a^\dagger}{b'}{c^\dagger}$,

\ind so by definition of $\smaller$ for angles $\I ab \OR \I bc \OR \s ac$.

This shows that $\forall\angle abc,\angle{a'}{b'}{c'}\ (\angle abc \smaller
\angle{a'}{b'}{c'} \imp \I ab \OR \I bc \OR \s ac)$.

\medbreak

(ii) follows by contraposing (i). \qed }

\theorem 4.25. (Side-angle-side)

\item{(i)} $\forall\angle abc,\angle{a'}{b'}{c'}\ (\s ac \imp \I ba \OR \I bc
\OR \angle abc \smaller \angle{a'}{b'}{c'})$

\item{(ii)} $\forall\angle abc,\angle{a'}{b'}{c'}\ (\C ba \and \C bc \and
\angle abc \cong \angle{a'}{b'}{c'} \imp \triangle abc \cong
\triangle{a'}{b'}{c'})$

\indentedlayout{

\proof

(i)

Consider any angles $\angle abc$ and $\angle{a'}{b'}{c'}$ such that $\s ac$.

\ind By theorem~4.3(iv) choose the point $a^* \sim_b a$ such that
$\seg b{a^*} \cong \seg{b'}{a'}$

\ind and the point $c^* \sim_b c$ such that $\seg b{c^*} \cong \seg{b'}{c'}$.

\ind Since $\s ac$, we have $\seg ac \shorter \seg{a^*}c \OR \seg{a^*}c
\shorter \seg{a^*}{c^*} \OR \seg{a^*}{c^*} \shorter \seg{a'}{c'}$.

\ind By theorem~4.2(ii) and theorem~4.3(iii), $\seg ac \shorter \seg{a^*}c \imp
a \apart a^* \imp \seg ba \incong \seg b{a^*} \cong \seg{b'}{a'}$.

\ind Similarly, $\seg{a^*}c \shorter \seg{a^*}{c^*} \imp c \apart c^* \imp
\seg bc \incong \seg b{c^*} \cong \seg{b'}{c'}$.

\ind Suppose $\seg{a^*}{c^*} \shorter \seg{a'}{c'}$.

\iind Choose a point $d$ such that $\B(b,a^*,d)$ and a point $e$ such that
$\B(b,c^*,e)$,

\iind and a point $d'$ such that $\B(b',a',d')$ and a point $e'$ such that
$\B(b',c',e')$.

\iind Then by theorem~2.23(iii) $a \sim_b a^* \sim_b d$ and $c \sim_b c^* \sim_b
e$ and $a' \sim_{b'} d'$ and $c' \sim_{b'} e'$,

\iind so by theorem~2.62(iv) $\angle abc = \angle dbe \smaller
\angle{d'}{b'}{e'} = \angle{a'}{b'}{c'}$.

\ind This shows that $\seg{a^*}{c^*} \shorter \seg{a'}{c'} \imp \angle abc
\smaller \angle{a'}{b'}{c'}$.

\ind Combining the three cases, $\I ba \OR \I bc \OR \angle abc \smaller
\angle{a'}{b'}{c'}$.

This shows that $\forall\angle abc,\angle{a'}{b'}{c'}\ (\s ac \imp \I ba \OR \I
bc \OR \angle abc \smaller \angle{a'}{b'}{c'})$.

\medbreak

(ii) follows by contraposing (i). \qed }

\theorem 4.26. $\forall a,b,c,d\ (a \apart b,c,d \and d \out ab \and \B(b,c,d)
\imp \angle bac \smaller \angle bad)$

\indentedlayout{

\proof

Consider any points $a,b,c,d$ such that $a \apart b,c,d$ and $d \out ab$ and
$\B(b,c,d)$.

\ind By theorem~4.3(iv) choose the point $d^* \sim_a c$ such that $\seg
a{d^*} \cong \seg ad$.

\ind Now $a \out bd = cd$, so $d \out ac = ad^*$,

\ind so $d \apart d^*$,

\ind so by theorem~4.4(iv) $\seg dd \shorter \seg d{d^*}$ and $\seg{d^*}{d^*}
\shorter \seg d{d^*}$.

\ind An instance of theorem~4.10(iv) is $a \apart d^*,d^*,c \and d^* \sim_a c
\and d^* \sim_a c \and \seg a{d^*} \cong \seg ad \and \seg a{d^*} \cong \seg
a{d^*} \and \seg ac \cong \seg ac \and \seg{d^*}{d^*} \shorter \seg d{d^*} \imp
\seg{d^*}c \shorter \seg dc$,

\ind so $\seg c{d^*} \shorter \seg cd$.

\ind An instance of axiom~4.7 is $\B(d,c,b) \and \B(d,c,b) \and \seg dd
\shorter \seg d{d^*} \imp \seg dc \incong \seg dc \OR \seg cb \incong \seg cb
\OR \seg cd \shorter \seg c{d^*} \OR \seg bd \longer \seg b{d^*}$,

\ind which gives $\seg bd \longer \seg b{d^*}$,

\ind so, by theorem~4.24(i) (side-side-side) and theorem~2.62(iv), $\angle bad
\longer \angle ba{d^*} = \angle bac$,

\ind i.e., $\angle bac \smaller \angle bad$.

This shows that $\forall a,b,c,d\ (a \apart b,c,d \and d \out ab \and \B(b,c,d)
\imp \angle bac \smaller \angle bad)$. \qed }

\theorem 4.27.

\item{(i)} $\incong$ is a distinction relation on triangles, and $\cong$ is its
negation

\item{(ii)} $\forall a,b,c,a',b',c'\
(\triangle abc \incong \triangle{a'}{b'}{c'} \iff \triangle bca \incong
\triangle{b'}{c'}{a'} \iff \triangle cab \incong \triangle{c'}{a'}{b'} \iff
\newline {\triangle bac \incong \triangle{b'}{a'}{c'}} \iff \triangle acb
\incong \triangle{a'}{c'}{b'} \iff \triangle cba \incong \triangle{c'}{b'}{a'})$

\item{(iii)} $\forall^\#a,b,c\ \forall^\#a',b',c'\
(\angle abc \incong \angle{a'}{b'}{c'} \OR \angle bca \incong \angle{b'}{c'}{a'}
\OR \angle cab \incong \angle{c'}{a'}{b'} \imp \triangle abc \incong
\triangle{a'}{b'}{c'})$

\item{(iv)} $\forall\angle abc,\angle{a'}{b'}{c'}\ (\triangle abc \incong
\triangle{a'}{b'}{c'} \imp \I ba \OR \I bc \OR \angle abc \incong
\angle{a'}{b'}{c'})$

\indentedlayout{

\proof

(i) There are three conditions (a)--(c) to verify for a distinction relation.

Consider any triangles $\triangle abc,\triangle{a'}{b'}{c'}$ such that
$\triangle abc \incong \triangle{a'}{b'}{c'}$.

\ind Then $\I ab \OR \I bc \OR \I ac$.

\ind Suppose $\I ab$.

\iind Then by theorem~4.2(i) $\seg ab \apart \seg{a'}{b'}$,

\iind which implies $a \apart a' \OR b \apart b'$.

\iind Applying the definition of apartness for polylines (\S2.7),
$\polyline{cabc} \apart \polyline{c'a'b'c'}$,

\iind i.e., $\triangle abc \apart \triangle{a'}{b'}{c'}$.

\ind This shows that $\I ab \imp \triangle abc \apart \triangle{a'}{b'}{c'}$.

\ind Similarly, $\I bc \imp \triangle abc \apart \triangle{a'}{b'}{c'}$ and $\I
ac \imp \triangle abc \apart \triangle{a'}{b'}{c'}$.

\ind Thus $\triangle abc \apart \triangle{a'}{b'}{c'}$.

This shows that $\forall\triangle abc,\triangle{a'}{b'}{c'}\ (\triangle abc
\incong \triangle{a'}{b'}{c'} \imp \triangle abc \apart \triangle{a'}{b'}{c'})$,
i.e., condition~(a).

Condition~(b), $\forall\triangle abc,\triangle{a'}{b'}{c'}\ (\triangle abc
\incong \triangle{a'}{b'}{c'} \imp \triangle{a'}{b'}{c'} \incong \triangle
abc)$, is immediate.

Consider any triangles $\triangle abc, \triangle{a'}{b'}{c'},
\triangle{a''}{b''}{c''}$ such that $\triangle abc \incong
\triangle{a''}{b''}{c''}$.

\ind Then $\seg ab \incong \seg{a''}{b''} \OR \seg bc \incong \seg{b''}{c''} \OR
\seg ac \incong \seg{a''}{c''}$.

\ind Suppose $\seg ab \incong \seg{a''}{b''}$.

\iind Then $\seg ab \incong \seg{a'}{b'} \OR \seg{a'}{b'} \incong
\seg{a''}{b''}$,

\iind so $\triangle abc \incong \triangle{a'}{b'}{c'} \OR
\triangle{a'}{b'}{c'} \incong \triangle{a''}{b''}{c''}$.

\ind This shows that $\seg ab \incong \seg{a''}{b''} \imp \triangle abc \incong
\triangle{a'}{b'}{c'} \OR \triangle{a'}{b'}{c'} \incong
\triangle{a''}{b''}{c''}$.

\ind Similarly, $\seg bc \incong \seg{b''}{c''} \imp \triangle abc \incong
\triangle{a'}{b'}{c'} \OR \triangle{a'}{b'}{c'} \incong
\triangle{a''}{b''}{c''}$,

\ind and $\seg ac \incong \seg{a''}{c''} \imp \triangle abc \incong
\triangle{a'}{b'}{c'} \OR \triangle{a'}{b'}{c'} \incong
\triangle{a''}{b''}{c''}$.

\ind Thus $\triangle abc \incong \triangle{a'}{b'}{c'} \OR
\triangle{a'}{b'}{c'} \incong \triangle{a''}{b''}{c''}$.

This shows that $\forall\triangle abc, \triangle{a'}{b'}{c'},
\triangle{a''}{b''}{c''}\ (\triangle abc \incong \triangle{a''}{b''}{c''} \imp
\triangle abc \incong \triangle{a'}{b'}{c'} \OR \triangle{a'}{b'}{c'} \incong
\triangle{a''}{b''}{c''})$, i.e., condition~(c).

This verifies that $\incong$ is a distinction relation.

It is immediate that $\forall\triangle abc, \triangle{a'}{b'}{c'}\ (\NOT\,
\triangle abc \incong \triangle{a'}{b'}{c'} \iff \triangle abc \cong
\triangle{a'}{b'}{c'})$.

\medbreak

(ii) follows immediately from the definition.

\smallbreak

(iii) follows from theorem~4.24(i) (side-side-side).

\medbreak

(iv)

Consider any angles $\angle abc,\angle{a'}{b'}{c'}$ such that $\triangle abc
\incong \triangle{a'}{b'}{c'}$.

\ind By definition, $\I ab \OR \I bc \OR \I ac$.

\ind Suppose $\I ac$.

\iind Then $\s ac \OR \l ac$,

\iind so, by theorem~4.25(i) (side-angle-side), $\I ba \OR \I bc \OR \angle abc
\smaller \angle{a'}{b'}{c'} \OR \angle abc \bigger \angle{a'}{b'}{c'}$,

\iind so $\I ba \OR \I bc \OR \angle abc \incong \angle{a'}{b'}{c'}$.

\ind This shows that $\I ac \imp \I ba \OR \I bc \OR \angle abc \incong
\angle{a'}{b'}{c'}$.

\ind Thus in all cases $\I ba \OR \I bc \OR \angle abc \incong
\angle{a'}{b'}{c'}$.

This shows that $\forall\angle abc,\angle{a'}{b'}{c'}\ (\triangle abc \incong
\triangle{a'}{b'}{c'} \imp \I ba \OR \I bc \OR \angle abc \incong
\angle{a'}{b'}{c'})$. \qed }

\theorem 4.28. (Addition of angles)

\item{(i)} $\forall a,b,c,d,a',b',c',d'\ (\seg ab \cong \seg ac \cong \seg ad
\cong \seg{a'}{b'} \cong \seg{a'}{c'} \cong \seg{a'}{d'} \and \s bd \imp {c
\out \angle bad} \OR \s bc \OR \s cd)$

\item{(ii)} $\forall a,b,c,d,a',b',c',d'\ (a \apart b,c,d \and a' \apart
b',c',d' \and \angle bad \smaller \angle{b'}{a'}{d'} \imp \newline c \out \angle
bad \OR {\angle bac \smaller \angle{b'}{a'}{c'}} \OR \angle cad \smaller
\angle{c'}{a'}{d'})$

\item{(iii)} $\forall a,b,c,d,a',b',c',d'\ (a \apart b,c,d \and a' \apart
b',c',d' \and c \in \angle bad \and c' \in \angle{b'}{a'}{d'} \and {\angle bac
\cong \angle{b'}{a'}{c'}} \and \angle cad \cong \angle{c'}{a'}{d'} \imp \angle
bad \cong \angle{b'}{a'}{d'})$

\item{(iv)} $\forall P,P'\ \forall a,b,c,d\from P\ \forall a',b',c',d'\from
P'\ (a \apart b,c,d \and a' \apart b',c',d' \and {b \simapart_{ac,P} d} \and {b'
\simapart_{a'c',P'} d'} \and \angle bad \incong \angle{b'}{a'}{d'} \imp \angle
bac \incong \angle{b'}{a'}{c'} \OR \angle cad \incong \angle{c'}{a'}{d'})$

\indentedlayout{

\proof

(i)

Consider any points $a,b,c,d,a',b',c',d'$ such that $\seg ab \cong \seg ac \cong
\seg ad \cong \seg{a'}{b'} \cong \seg{a'}{c'} \cong \seg{a'}{d'}$ and $\s bd$.

\ind By theorem~4.4(i) $b' \apart d'$,

\ind so $b' \apart a' \OR a' \apart d'$,

\ind so by theorem~4.4(v) $a \apart b,c,d$ and $a' \apart b',c',d'$.

\ind Since $\s bd$, theorem~4.2(iii,iv) give $b \apart c \OR \s cd
\OR b' \apart c'$,

\ind and theorem~4.4(v) gives $b' \apart c' \imp b \apart c \OR \s bc$,

\ind so $b \apart c \OR \s bc \OR \s cd$.~(1)

\ind Similarly, since $\s bd$, theorem~4.2(iii,iv) give $c \apart d \OR \s bc
\OR c' \apart d'$,

\ind and theorem~4.4(v) gives $c' \apart d' \imp c \apart d \OR \s cd$,

\ind so $c \apart d \OR \s bc \OR \s cd$.~(2)

\ind Suppose $c \apart d$.

\iind By theorem~4.13 choose a plane $P$ such that $a \in P$ and $d
\simapart_P c$.

\iind Then by theorem~2.15(i) $d \apart b \OR b \simapart_P c$,

\iind i.e., $d \apart b \OR b,d \simapart_P c$,

\iind so $d \apart b \OR c \out \angle bad$.

\ind This shows that $c \apart d \imp d \apart b \OR c \out \angle bad$.~(3)

\ind By axiom~4.2 choose a point $b^*$ such that $\B(b,a,b^*)$ and $\seg ab
\cong \seg a{b^*}$.

\ind Then by theorem~2.40(ix) $a \in \seg b{b^*}$.

\ind Suppose $\seg b{b^*} \shorter \seg{b'}{d'}$.

\iind By theorem~4.7(i) $a \out \seg b{b^*} \OR \seg ba \shorter \seg{b'}{a'}
\OR \seg a{b^*} \shorter \seg{a'}{d'}$,

\iind but all three disjuncts are false.

\ind This shows that $\seg{b'}{d'} \shortereq \seg b{b^*}$.

\ind Hence $\seg bd \shorter \seg{b'}{d'} \shortereq \seg b{b^*}$,

\ind and so by theorem~4.2(ii) $d \apart b^*$.

\ind Suppose $\apart\!(b,c,d)$.

\iind Then $\apart\!(b,b^*,d)$,

\iind so by axiom~4.3 $\seg ad \incong \seg ab;\seg a{b^*} \OR d \out bb^*$,

\iind i.e., $d \out bb^* = ab = ab^*$.

\iind Choose a plane $P \equiv abd$.

\iind Then $b^* \in ab \liesin P$, and $b,b^* \out ad \liesin P$,

\iind so $b \simapart_{ad,P} b^*$,

\iind so by theorem~2.65 $b^* \out \angle bad$,

\iind so $b^* \apart c \OR c \out \angle bad$.~(4)

\iind Suppose $b^* \apart c$.

\iiind Then $\apart\!(b,b^*,c)$,

\iiind so by axiom~4.3 $\seg ac \incong \seg ab;\seg a{b^*} \OR c \out bb^*$,

\iiind i.e., $c \out bb^* = ab$.

\iiind By theorem~4.15(iv) choose the point $c_1$ such that $c_1 \sim_{ab,P} d$
and $\seg ac \cong \seg a{c_1}$ and $\seg bc \cong \seg b{c_1}$.

\iiind Then $c_1 \in P$ and $c_1 \out ab$.

\iiind By axiom~4.2 choose a point $d^*$ such that $\B(d,a,d^*)$ and $\seg
ad \cong \seg a{d^*}$.

\iiind Then $d^* \in ad \liesin P$,

\iiind and, since $a \in ab$ and $d \out ab$, theorem~2.17(viii) gives
$d \simapart_{ab,P} d^*$.

\iiind Since $c_1 \sim_{ab,P} d \simapart_{ab,P} d^*$, we have $c_1 \apart d^*$.

\iiind Suppose $c_1 \apart d$.

\iiiind Then $\apart\!(c_1,d,d^*)$,

\iiiind so by axiom~4.3 $\seg a{c_1} \incong \seg ad;\seg a{d^*} \OR c_1 \out
dd^*$,

\iiiind i.e., $c_1 \out dd^* = ad$,

\iiiind and we also have $b \out ad$,

\iiiind so $c_1 \sim_{ad,P} b \OR c_1 \simapart_{ad,P} b$.~(5)

\iiiind Suppose $c_1 \sim_{ad,P} b$.

\iiiiind By theorem~2.24(ii) $b \simapart_{ac_1,P} d$,

\iiiiind so choose a point $f\from ac_1$ such that $\B(b,f,d)$.

\iiiiind Then by theorem~2.40(ix) $f \in \seg bd$,

\iiiiind and by theorem~2.14(vii) $c_1 \sim_{ab,P} d \sim_{ab,P} f$,

\iiiiind so, since $ab \apart ac_1 \liesin P$ and $c_1,f \in ac_1$,
theorem~2.23(vi) gives $c_1 \sim_a f$.

\iiiiind Now, $a \apart f$ and $a' \apart c'$,

\iiiiind so by theorem~4.3(iv) choose the point $f' \sim_{a'} c'$ such that
$\C af$.

\iiiiind Theorem~4.7(i) says $\s bd \imp f \out \seg bd \OR \s bf \OR \s fd$

\iiiiind and hence $\s bf \OR \s fd$,

\iiiiind so by theorem~4.10(iv) $\seg b{c_1} \shorter \seg{b'}{c'} \OR
\seg{c_1}d \shorter \seg{c'}{d'}$.

\iiiind This shows that $c_1 \sim_{ad,P} b \imp \seg b{c_1} \shorter
\seg{b'}{c'} \OR \seg{c_1}d \shorter \seg{c'}{d'}$.~(6)

\iiiind By theorem~2.65 $c_1 \simapart_{ad,P} b \imp c_1 \out \angle bad$.~(7)

\iiiind By (5), (6) and (7), $c_1 \out \angle bad \OR \seg b{c_1} \shorter
\seg{b'}{c'} \OR \seg{c_1}d \shorter \seg{c'}{d'}$.

\iiind This shows that $c_1 \apart d \imp c_1 \out \angle bad \OR \seg b{c_1}
\shorter \seg{b'}{c'} \OR \seg{c_1}d \shorter \seg{c'}{d'}$.

\iiind Since $c \apart d$, we have $c \apart c_1 \OR c_1 \apart d$,

\iiind and so $c \apart c_1 \OR c_1 \out \angle bad \OR \seg b{c_1}
\shorter \seg{b'}{c'} \OR \seg{c_1}d \shorter \seg{c'}{d'}$,

\iiind and so $c \apart c_1 \OR c \out \angle bad \OR \s bc \OR \s cd$.~(8)

\iiind By axiom~4.5 choose points $e,c_2$ such that $e \in ab$ and
$\B(c_1,e,c_2)$ and $\seg ac \cong \seg a{c_2}$ and $\seg bc \cong \seg b{c_2}$.

\iiind Then $e \in ab \liesin P$, so $c_2 \in c_1e \liesin P$.

\iiind Since $c_1 \out ab$ and $e \in ab$ theorem~2.17(viii) gives $c_2
\simapart_{ab,P} c_1 \sim_{ab,P} d$,

\iiind so by theorem~2.65 $c_2 \out \angle bad$.

\iiind so $c \apart c_2 \OR c \out \angle bad$.~(9)

\iiind Suppose $c \apart c_1,c_2$.

\iiiind Then $\apart\!(c,c_1,c_2)$,

\iiiind so by axiom~4.6 $\seg ac \incong \seg a{c_1};\seg a{c_2} \OR \seg bc
\incong \seg b{c_1};\seg b{c_2} \OR a,c_1,c_2,c \text{ contraplanar}
\OR b,c_1,c_2,c \text{ contraplanar}$,

\iiiind and since $a,b,c_1,c_2 \in P$ this implies $c \out P$,

\iiiind so by theorem~2.64 $c \out \angle bad$.

\iiind This shows that $c \apart c_1,c_2 \imp c \out \angle bad$.~(10)

\iiind By (8), (9) and (10), $c \out \angle bad \OR \s bc \OR \s cd$.

\iind This shows that $b^* \apart c \imp c \out \angle bad \OR \s bc \OR \s
cd$.~(11)

\iind By (4) and (11), $c \out \angle bad \OR \s bc \OR \s cd$.

\ind This shows that $\apart\!(b,c,d) \imp c \out \angle bad \OR \s bc \OR \s
cd$.~(12)

\ind By (1), (2), (3) and (12), $c \out \angle bad \OR \s bc \OR \s cd$.

This shows that $\forall a,b,c,d,a',b',c',d'\ (\seg ab \cong \seg ac \cong \seg
ad \cong \seg{a'}{b'} \cong \seg{a'}{c'} \cong \seg{a'}{d'} \and \s bd \imp {c
\out \angle bad} \OR \s bc \OR \s cd)$.

\medbreak

(ii)

Consider any points $a,b,c,d,a',b',c',d'$ such that $a \apart b,c,d$ and $a'
\apart b',c',d'$ and $\angle bad \smaller \angle{b'}{a'}{d'}$.

\ind By theorem~4.11 choose points $b^*,c^*,d^*,b^\dagger,c^\dagger,d^\dagger$
such that $\B(a,b^*,b)$ and $\B(a,c^*,c)$ and $\B(a,d^*,d)$ and
$\B(a',b^\dagger,b')$ and $\B(a',c^\dagger,c')$ and $\B(a',d^\dagger,d')$ and
$\seg a{b^*} \cong \seg a{c^*} \cong \seg a{d^*} \cong \seg{a'}{b^\dagger} \cong
\seg{a'}{c^\dagger} \cong \seg{a'}{d^\dagger}$.

\ind Since $\angle bad \smaller \angle{b'}{a'}{d'}$, by definition
$\seg{b^*}{d^*} \shorter \seg{b^\dagger}{d^\dagger}$,

\ind so by part~(i) $c^* \out \angle{b^*}a{d^*} \OR \seg{b^*}{c^*} \shorter
\seg{b^\dagger}{c^\dagger} \OR \seg{c^*}{d^*} \shorter
\seg{c^\dagger}{d^\dagger}$.

\ind Now, by theorem~2.23(iii), $c^* \sim_a c$,

\ind so, by theorem~2.63(iii) and theorem~2.62(v), $c^* \out
\angle{b^*}a{d^*} \imp c \out \angle{b^*}a{d^*} = \angle bad$,

\ind so $c \out \angle bad \OR \angle bac \smaller \angle{b'}{a'}{c'} \OR
\angle cad \smaller \angle{c'}{a'}{d'}$.

This shows that $\forall a,b,c,d,a',b',c',d'\ (a \apart b,c,d \and a' \apart
b',c',d' \and \angle bad \smaller \angle{b'}{a'}{d'} \imp {c \out \angle bad}
\OR {\angle bac \smaller \angle{b'}{a'}{c'}} \OR \angle cad \smaller
\angle{c'}{a'}{d'})$.

\medbreak

(iii) follows by contraposing (ii).

\medbreak

(iv)

Consider any planes $P,P'$ and points $a,b,c,d\from P$ and $a',b',c',d'\from P'$
such that $a \apart b,c,d$ and $a' \apart b',c',d'$ and $b \simapart_{ac,P} d$
and $b' \simapart_{a'c',P'} d'$ and $\angle bad \incong \angle{b'}{a'}{d'}$.

\ind Now, $\angle bad \smaller \angle{b'}{a'}{d'} \OR \angle{b'}{a'}{d'}
\smaller \angle bad$.~(1)

\ind Suppose $\angle bad \smaller \angle{b'}{a'}{d'}$.

\iind By theorem~4.3(iv) choose the point $b^* \sim_{a'} b'$ such that
$\seg ab \cong \seg{a'}{b^*}$, the point $c^* \sim_{a'} c'$ such that $\seg ac
\cong \seg{a'}{c^*}$, and the point $d^* \sim_{a'} d'$ such that $\seg ad \cong
\seg{a'}{d^*}$.

\iind Since $b \simapart_{ac,P} d$ choose a point $e \from ac$ such that
$\B(b,e,d)$.

\iind By theorem~4.15(i) choose a point $e' \from a'c^*$ such that $\C ae$ and
$\seg ce \cong \seg{c^*}{e'}$.

\iind By theorem~2.62(iv) $\angle bad \smaller \angle{b'}{a'}{d'} =
\angle{b^*}{a'}{d^*}$,

\iind so by theorem~4.24(i) (side-side-side) $\seg bd \shorter \seg{b^*}{d^*}$,

\iind so by theorem~4.7(i) $e \out \seg bd \OR \seg be \shorter \seg{b^*}{e'}
\OR \seg ed \shorter \seg{e'}{d^*}$.~(2)

\iind Since $\B(b,e,d)$, theorem~2.40(ix) gives $e \in \seg bd$.~(3)

\iind Suppose $\seg be \shorter \seg{b^*}{e'}$.

\iiind Theorem~4.10(ii) gives $\seg ea \incong \seg{e'}{a'} \OR \seg ac \incong
\seg{a'}{c^*} \OR \seg ec \incong \seg{e'}{c^*} \OR \seg ba \incong
\seg{b^*}{a'} \OR \seg bc \incong \seg{b^*}{c^*}$,

\iiind so in fact $\seg bc \incong \seg{b^*}{c^*}$,

\iiind so by theorem~4.25(i) (side-angle-side) $\angle bac \incong
\angle{b^*}{a'}{c^*} = \angle{b'}{a'}{c'}$.

\iind This shows that $\seg be \shorter \seg{b^*}{e'} \imp \angle bac \incong
\angle{b'}{a'}{c'}$.~(4)

\iind Similarly $\seg ed \shorter \seg{e'}{d^*} \imp \angle cad \incong
\angle{c'}{a'}{d'}$.~(5)

\iind By (2), (3), (4) and (5), $\angle bac \incong \angle{b'}{a'}{c'} \OR
\angle cad \incong \angle{c'}{a'}{d'}$.

\ind This shows that $\angle bad \smaller \angle{b'}{a'}{d'} \imp \angle bac
\incong \angle{b'}{a'}{c'} \OR \angle cad \incong \angle{c'}{a'}{d'}$.~(6)

\ind Similarly, $\angle{b'}{a'}{d'} \smaller \angle bad \imp \angle bac \incong
\angle{b'}{a'}{c'} \OR \angle cad \incong \angle{c'}{a'}{d'}$.~(7)

\ind By (1), (6) and (7), $\angle bac \incong \angle{b'}{a'}{c'} \OR \angle cad
\incong \angle{c'}{a'}{d'}$.

This shows that $\forall P,P'\ \forall a,b,c,d\from P\ \forall a',b',c',d'\from
P'\ (a \apart b,c,d \and a' \apart b',c',d' \and {b \simapart_{ac,P} d} \and {b'
\simapart_{a'c',P'} d'} \and \angle bad \incong \angle{b'}{a'}{d'} \imp \angle
bac \incong \angle{b'}{a'}{c'} \OR \angle cad \incong \angle{c'}{a'}{d'})$. \qed
}

\theorem 4.29. (Subtraction of angles)

\item{(i)} $\forall a,b,c,d,a',b',c',d'\ (\seg ab \cong \seg
ac \cong \seg ad \cong \seg{a'}{b'} \cong \seg{a'}{c'} \cong \seg{a'}{d'} \and
\l cd \imp {c \out \angle bad} \OR \l bd \OR \s bc)$

\item{(ii)} $\forall a,b,c,d,a',b',c',d'\ (a \apart b,c,d \and a' \apart
b',c',d' \and \angle cad \bigger \angle{c'}{a'}{d'} \imp \newline c \out \angle
bad \OR {\angle bad \bigger \angle{b'}{a'}{d'}} \OR \angle bac \smaller
\angle{b'}{a'}{c'})$

\item{(iii)} $\forall a,b,c,d,a',b',c',d'\ (a \apart b,c,d \and a' \apart
b',c',d' \and c \in \angle bad \and c' \in \angle{b'}{a'}{d'} \and {\angle bad
\cong \angle{b'}{a'}{d'}} \and \angle bac \cong \angle{b'}{a'}{c'} \imp \angle
cad \cong \angle{c'}{a'}{d'})$

\item{(iv)} $\forall P,P'\ \forall a,b,c,d\from P\ \forall a',b',c',d'\from P'\
(a \apart b,c,d \and a' \apart b',c',d' \and c \sim_{ab,P} d \and {c'
\sim_{a'b',P'} d'} \and \angle cad \incong \angle{c'}{a'}{d'} \imp \angle bac
\incong \angle{b'}{a'}{c'} \OR \angle bad \incong \angle{b'}{a'}{d'})$

\indentedlayout{

\proof

(i)

Consider any points $a,b,c,d,a',b',c',d'$ such that $\seg ab \cong \seg ac \cong
\seg ad \cong \seg{a'}{b'} \cong \seg{a'}{c'} \cong \seg{a'}{d'}$ and $\l cd$.

\ind By theorem~4.4(i) $c \apart d$,

\ind so $c \apart a \OR a \apart d$,

\ind so by theorem~4.4(v) $a \apart b,c,d$ and $a' \apart b',c',d'$.

\ind Since $\l cd$, theorem~4.2(iii,iv) give $c \apart b \OR \l bd \OR b'
\apart c'$,

\ind whereas theorem~4.4(v) gives $b' \apart c' \imp b \apart c \OR \s bc$,

\ind so $b \apart c \OR \l bd \OR \s bc$.~(1)

\ind By theorem~4.13 choose a plane $P$ such that $a \in P$ and $c \simapart_P
d$.

\ind Then $d \out P$,

\ind so $d \apart b \OR b \out P$,

\ind so $d \apart b \OR d \simapart_P b \OR d \sim_P b$.

\ind Theorem~2.14(iii) gives $d \simapart_P b \imp d \apart b$,

\ind whereas by definition $d \sim_P b \imp c \out \angle bad$,

\ind so $d \apart b \OR c \out \angle bad$.~(2)

\ind By axiom~4.2 choose a point $d^*$ such that $\B(d,a,d^*)$ and $\seg ad
\cong \seg a{d^*}$,

\ind and choose a point $d^\dagger$ such that $\B(d',a',d^\dagger)$ and
$\seg{a'}{d'} \cong \seg{a'}{d^\dagger}$.

\ind An instance of axiom~4.7 is

\ind $\B(d',a',d^\dagger) \and \B(d,a,d^*) \and \seg{d'}{c'} \shorter \seg dc
\imp \seg{d'}{a'} \incong \seg da \OR \seg{a'}{d^\dagger} \incong \seg a{d^*}
\OR \seg{a'}{c'} \shorter \seg ac \OR \seg{d^\dagger}{c'} \longer \seg{d^*}c$.

\ind This gives $\seg{d^\dagger}{c'} \longer \seg{d^*}c$,

\ind hence $d^\dagger \apart b' \OR \seg{b'}{c'} \longer \seg bc \OR b \apart
d^*$.~(3)

\ind Suppose $d^\dagger \apart b'$.

\iind By theorem~4.4(v), $b \apart d^* \OR \seg b{d^*} \shorter
\seg{b'}{d^\dagger}$.

\iind An instance of axiom~4.7 is

\iind $\B(d^*,a,d) \and \B(d^\dagger,a',d') \and \seg{d^*}b \shorter
\seg{d^\dagger}{b'} \imp \seg{d^*}a \incong \seg{d^\dagger}{a'} \OR \seg ad
\incong \seg{a'}{d'} \OR \s ab \OR \l db$,

\iind which gives $b \apart d^* \OR \l bd$.

\ind This shows that $d^\dagger \apart b' \imp b \apart d^* \OR \l bd$.~(4)

\ind By (3) and (4), $b \apart d^* \OR \l bd \OR \s bc$.~(5)

\ind Suppose $b \apart c,d,d^*$.

\iind Then $\apart\!(b,d,d^*)$,

\iind so by axiom~4.3 $\seg ab \incong \seg ad;\seg a{d^*} \OR b \out dd^*$,

\iind i.e., $b \out dd^* = ad = ad^*$.

\iind Choose a plane $P \equiv abd$.

\iind Then $d^* \in ad \liesin P$.

\iind Also, $d,d^* \out ab$,

\iind so $d \simapart_{ab,P} d^*$,

\iind so by theorem~2.65 $d^* \out \angle bad$,

\iind so $d^* \apart c \OR c \out \angle bad$.~(6)

\iind Suppose $d^* \apart c$.

\iiind Then $\apart\!(c,d,d^*)$,

\iiind so by axiom~4.3 $\seg ac \incong \seg ad;\seg a{d^*} \OR c \out dd^*$,

\iiind i.e., $c \out dd^* = ad$,

\iiind So by theorem~4.15(iv) choose the point $c_1$ such that $c_1 \sim_{ad,P}
b$ and $\seg ac \cong \seg a{c_1}$ and $\seg dc \cong \seg d{c_1}$.

\iiind Then $c_1 \in P$ and $c_1 \out ad$.

\iiind By axiom~4.2 choose a point $b^*$ such that $\B(b,a,b^*)$ and $\seg ab
\cong \seg a{b^*}$.

\iiind Then $b^* \in ab \liesin P$,

\iiind and since $b \out ad$ and $a \in ad$ theorem~2.17(viii) gives $b
\simapart_{ad,P} b^*$,

\iiind giving $c_1 \sim_{ad,P} b \simapart_{ad,P} b^*$,

\iiind so by theorem~2.14(iii) $c_1 \apart b^*$.

\iiind Suppose $c_1 \apart b$ and $\seg{c_1}d \longer \seg{c'}{d'}$.

\iiiind Then $\apart\!(c_1,b,b^*)$,

\iiiind so by axiom~4.3 $\seg a{c_1} \incong \seg ab;\seg a{b^*} \OR c_1 \out
bb^*$,

\iiiind i.e., $c_1 \out bb^* = ab$,

\iiiind so $c_1 \sim_{ab,P} d \OR c_1 \simapart_{ab,P} d$.~(7)

\iiiind Suppose $c_1 \sim_{ab,P} d$.

\iiiiind By theorem~2.24(ii) $b \simapart_{ac_1,P} d$,

\iiiiind so choose a point $f \from ac_1$ such that $\B(b,f,d)$.

\iiiiind Then by theorem~2.40(ix) $f \in \seg bd$,

\iiiiind and by theorem~2.17(vii) $c_1 \sim_{ad,P} b \sim_{ad,P} f$,

\iiiiind so, since $ac_1 \apart ad \liesin P$ and $c_1,f \in ac_1$,
theorem~2.23(vi) gives $c_1 \sim_a f$.

\iiiiind Since $a \apart f$ and $a' \apart c'$, by theorem~4.3(iv) choose the
point $f' \sim_{a'} c'$ such that $\C af$.

\iiiiind An instance of axiom~4.4 is $\l fd \imp f \out \seg bd \OR \l bd \OR
\s bf$,

\iiiiind which by theorem~4.10(iv) may be rewritten

\iiiiind $\seg{c_1}d \longer \seg{c'}{d'} \imp f \out \seg bd \OR \l bd \OR
\seg b{c_1} \shorter \seg{b'}{c'}$,

\iiiiind and hence $\l bd \OR \seg b{c_1} \shorter \seg{b'}{c'}$.

\iiiind This shows that $c_1 \sim_{ab,P} d \imp \l bd \OR \seg b{c_1} \shorter
\seg{b'}{c'}$.~(8)

\iiiind Theorem~2.65 gives $c_1 \simapart_{ab,P} d \imp c_1 \out \angle
bad$.~(9)

\iiiind By (7), (8) and (9), $c_1 \out \angle bad \OR \l bd \OR \seg b{c_1}
\shorter \seg{b'}{c'}$.

\iiind This shows that $c_1 \apart b \and \seg{c_1}d \longer \seg{c'}{d'} \imp
c_1 \out \angle bad \OR \l bd \OR \seg b{c_1} \shorter \seg{b'}{c'}$.

\iiind Now, since $c \apart b$, we have $c \apart c_1 \OR c_1 \apart b$,

\iiind and, since $\l cd$, we have $c \apart c_1 \OR \seg{c_1}d \longer
\seg{c'}{d'}$,

\iiind so the last three give $c \apart c_1 \OR c_1 \out \angle bad \OR \l bd
\OR \seg b{c_1} \shorter \seg{b'}{c'}$,

\iiind so $c \apart c_1 \OR c \out \angle bad \OR \l bd \OR \s bc$.~(10)

\iiind By axiom~4.5 choose points $e,c_2$ such that $e \in ad$ and
$\B(c_1,e,c_2)$ and $\seg ac \cong \seg a{c_2}$ and $\seg dc \cong \seg d{c_2}$.

\iiind Then $c_2 \in P$,

\iiind and, since $c_1 \out ad$ and $e \in ad$, theorem~2.17(viii) gives $c_2
\simapart_{ad,P} c_1 \sim_{ad,P} b$,

\iiind so by theorem~2.65 $c_2 \out \angle bad$,

\iiind so $c_2 \apart c \OR c \out \angle bad$.~(11)

\iiind Suppose $c \apart c_1,c_2$.

\iiiind Then $\apart\!(c,c_1,c_2)$,

\iiiind so by axiom~4.6 $\seg ac \incong \seg a{c_1};\seg a{c_2} \OR
\seg dc \incong \seg d{c_1};\seg d{c_2} \OR a,c_1,c_2,c \text{ contraplanar}
\OR d,c_1,c_2,c \text{ contraplanar}$,

\iiiind and since $a,d,c_1,c_2 \in P$ this implies $c \out P$,

\iiiind and hence by theorem~2.64 $c \out \angle bad$.

\iiind This shows that $c \apart c_1,c_2 \imp c \out \angle bad$.~(12)

\iiind By (10), (11) and (12), $c \out \angle bad \OR \l bd \OR \s bc$.

\iind This shows that $d^* \apart c \imp c \out \angle bad \OR \l bd \OR \s
bc$.~(13)

\iind By (6) and (13), $c \out \angle bad \OR \l bd \OR \s bc$.

\ind This shows that $b \apart c,d,d^* \imp c \out \angle bad \OR \l bd \OR
\s bc$.~(14)

\ind By (1), (2), (5) and (14), $c \out \angle bad \OR \l bd \OR \s bc$.

This shows that $\forall a,b,c,d,a',b',c',d'\ (\seg ab \cong \seg ac \cong \seg
ad \cong \seg{a'}{b'} \cong \seg{a'}{c'} \cong \seg{a'}{d'} \and \l cd \imp {c
\out \angle bad} \OR \l bd \OR \s bc)$.

\medbreak

(ii)

Consider any points $a,b,c,d,a',b',c',d'$ such that $a \apart b,c,d$ and $a'
\apart b',c',d'$ and $\angle cad \bigger \angle{c'}{a'}{d'}$.

\ind By theorem~4.11 choose points $b^*,c^*,d^*,b^\dagger,c^\dagger,d^\dagger$
such that $\B(a,b^*,b)$ and $\B(a,c^*,c)$ and $\B(a,d^*,d)$ and
$\B(a',b^\dagger,d')$ and $\B(a',c^\dagger,c')$ and $\B(a',d^\dagger,d')$ and
$\seg a{b^*} \cong \seg a{c^*} \cong \seg a{d^*} \cong \seg{a'}{b^\dagger} \cong
\seg{a'}{c^\dagger} \cong \seg{a'}{d^\dagger}$.

\ind Then, since $\angle cad \bigger \angle{c'}{a'}{d'}$, by definition
$\seg{c^*}{d^*} \longer \seg{c^\dagger}{d^\dagger}$,

\ind so by part~(i) $c^* \out \angle{b^*}a{d^*} \OR \seg{b^*}{d^*} \longer
\seg{b^\dagger}{d^\dagger} \OR \seg{b^*}{c^*} \shorter
\seg{b^\dagger}{c^\dagger}$.

\ind By theorem~2.23(iii) $c \sim_a c^*$,

\ind so, by theorem~2.63(iii) and theorem~2.62(v), $c^* \out
\angle{b^*}a{d^*} \imp c \out \angle{b^*}a{d^*} = \angle bad$,

\ind so $c \out \angle bad \OR {\angle bad \bigger \angle{b'}{a'}{d'}} \OR
\angle bac \smaller \angle{b'}{a'}{c'}$.

This shows that $\forall a,b,c,d,a',b',c',d'\ (a \apart b,c,d \and a' \apart
b',c',d' \and \angle cad \bigger \angle{c'}{a'}{d'} \imp {c \out \angle bad} \OR
{\angle bad \bigger \angle{b'}{a'}{d'}} \OR \angle bac \smaller
\angle{b'}{a'}{c'})$.

\medbreak

(iii) follows by contraposing (ii).

\medbreak

(iv)

Consider any planes $P,P'$ and any points $a,b,c,d\from P$ and $a',b',c',d'\from
P'$ such that $a \apart b,c,d$ and $a' \apart b',c',d'$ and $c \sim_{ab,P} d$
and $c' \sim_{a'b',P'} d'$ and $\angle cad \incong \angle{c'}{a'}{d'}$.

\ind Then $c,d \out ab$ and $c',d' \out a'b'$.

\ind By theorem~2.25 choose a line $l'$ and point $e',f'$ such that $b',e',f'\in
l'$ and $\B(a',e',c')$ and $\B(a',f',d')$.

\ind Then $e' \in a'c' \liesin P'$ and $f' \in a'd' \liesin P'$.

\ind Also, $b' \out a'c' = a'e'$ and $b' \out a'd' = a'f'$, so $e',f' \out
a'b'$, so $e',f' \apart a',b'$,

\ind so $l' = b'e' \liesin P'$ and $a'b' \liesin P'$, and $a' \out l'$, so $l'
\apart a'b'$.

\ind By theorem~2.16(vii) $e' \sim_{a'b',P'} c' \sim_{a'b',P'} d' \sim_{a'b',P'}
f'$,

\ind so by theorem~2.23(vi) $e' \sim_{b'} f'$.

\ind By theorem~4.3(iv) choose the point $b^*\sim_a b$ such that
$\seg a{b^*} \cong \seg{a'}{b'}$.

\ind Then $b^* \in ab \liesin P$,

\ind and $c,d \out ab = a{b^*}$.

\ind By theorem~4.15(iv) choose the point $e^*$ such that $e^* \sim_{ab^*,P} c$
and $\seg{a'}{e'} \cong \seg a{e^*}$ and $\seg{b'}{e'} \cong \seg{b^*}{e^*}$.

\ind Then $\triangle a{b^*}{e^*} \cong \triangle{a'}{b'}{e'}$,

\ind and $e^* \in P$, and $e^* \out ab^* = ab$, so $e^* \apart a,b^*$.

\ind By theorem~4.3(iv) choose the point $f^* \sim_{b^*} e^*$ such that
$\seg{b^*}{f^*} \cong \seg{b'}{f'}$.

\ind Then $f^* \in b^*e^* \liesin P$,

\ind and by theorem~4.5(ii) $\seg{e^*}{f^*} \cong \seg{e'}{f'}$.

\ind Also,
$$\hskip-1pt\eqqalign\ {
\angle a{b^*}{f^*} &= \angle a{b^*}{e^*}
&\text{by theorem~2.62(iv), since $e^* \sim_{b^*} f^*$}\cr
&\cong \angle{a'}{b'}{e'}
&\text{by theorem~4.24(ii) (side-side-side), since $\triangle a{b^*}{e^*} \cong
\triangle{a'}{b'}{e'}$} \cr
&= \angle{a'}{b'}{f'}
&\text{by theorem~2.62(iv), since $e' \sim_{b'} f'$,}\cr
}$$

\ind so by theorem~4.25(ii) (side-angle-side) $\triangle a{b^*}{f^*} \cong
\triangle{a'}{b'}{f'}$, i.e., $\seg a{f^*} \cong \seg{a'}{f'}$,

\ind so $\triangle{e^*}a{f^*} \cong \triangle{e'}{a'}{f'}$ and
$a \apart f^*$.

\ind By theorem~4.3(iv) choose the point $c^* \sim_a c$ such that
$\seg a{c^*} \cong \seg a{e^*}$,

\ind and choose a point $d^* \sim_a d$ such that $\seg a{d^*} \cong \seg
a{f^*}$.

\ind Then $c^* \in ac \liesin P$ and $d^* \in ad \liesin P$,

\ind Note that $ab^*,ac,ad,b^*e^* \liesin P$,

\ind and since $c \out ab^*$ theorem~2.23(vii) gives $e^* \sim_{ab^*,P} c
\sim_{ab^*,P} c^*$.

\ind and
$$\eqqalign\quad{
f^* &\sim_{ab^*,P} e^*
&\text{by theorem~2.23(vii), since $f^* \sim_{b^*} e^*$ and $e^* \out ab^*$} \cr
&\sim_{ab^*,P} c
&\text{by the choice of $e^*$}\cr
&\sim_{ab^*,P} d
&\text{since $c \sim_{ab,P} d$ and $ab=ab^*$}\cr
&\sim_{ab^*,P} d^*
&\text{by theorem~2.23(vii), since $d \sim_a d^*$ and $d \out ab^*$.}\cr
}$$

\ind Then
$$\eqqalign\,{
\angle{c^*}a{d^*} &= \angle cad
&\text{by theorem~2.62(iv), since $c \sim_a c^*$ and $d \sim_a d^*$}\cr
&\incong \angle{c'}{a'}{d'}
&\text{by hypothesis}\cr
&= \angle{e'}{a'}{f'}
&\text{by theorem~2.62(v), since $B(a',e',c')$ and $\B(a',f',d')$} \cr
&\cong \angle{e^*}a{f^*}
&\text{by theorem~4.24(ii) (side-side-side), since $\triangle{e^*}a{f^*} \cong
\triangle{e'}{a'}{f'}$,}\cr
}$$

\ind so, by theorem~4.24(i) (side-side-side), $\seg{c^*}{d^*} \incong
\seg{e^*}{f^*}$,

\ind so $\seg{c^*}{d^*} \apart \seg{e^*}{f^*}$,

\ind so, by definition of $\apart$ for line segments, $c^* \apart e^* \OR
d^* \apart f^*$.

\ind Suppose $c^* \apart e^*$.

\iind Then since $c^* \sim_{ab^*,P} e^*$ theorem~4.15(ii) gives $\seg a{c^*}
\incong \seg a{e^*} \OR \seg{b^*}{c^*} \incong \seg{b^*}{e^*}$,

\iind so in fact $\seg{b^*}{c^*} \incong \seg{b^*}{e^*} \cong \seg{b'}{e'}$,

\iind so
$$\hskip-7pt\eqqalign\ {
\angle bac &= \angle{b^*}a{c^*}
&\text{by theorem~2.62(iv), since $b \sim_a b^*$ and $c \sim_a c^*$}\cr
&\incong \angle{b'}{a'}{e'}
&\text{by theorem~4.25(i) (side-angle-side), since $\seg a{c^*} \cong \seg
a{e^*} \cong \seg{a'}{e'}$}\cr
&=\angle{b'}{a'}{c'}
&\text{by theorem~2.62(v), since $\B(a',e',c')$.}\cr
}$$

\ind This shows that $c^* \apart e^* \imp \angle bac \incong
\angle{b'}{a'}{c'}$.

\ind Suppose $d^* \apart f^*$.

\iind Then since $d^* \sim_{ab^*,P} f^*$ theorem~4.15(ii) gives $\seg a{d^*}
\incong \seg a{f^*} \OR \seg{b^*}{d^*} \incong \seg{b^*}{f^*}$,

\iind so in fact $\seg{b^*}{d^*} \incong \seg{b^*}{f^*} \cong \seg{b'}{f'}$,

\iind so
$$\hskip-13pt\eqqalign\ {
\angle bad &= \angle{b^*}a{d^*}
&\text{by theorem~2.62(iv), since $b \sim_a b^*$ and $d \sim_a d^*$}\cr
&\incong \angle{b'}{a'}{f'}
&\text{by theorem~4.25(i) (side-angle-side), since $\seg a{d^*} \cong \seg
a{f^*} \cong \seg{a'}{f'}$}\cr
&=\angle{b'}{a'}{d'}
&\text{by theorem~2.62(v), since $\B(a',f',d')$.}\cr
}$$

\ind This shows that $d^* \apart f^* \imp \angle bad \incong
\angle{b'}{a'}{d'}$.

\ind Combining the two cases, $\angle bac \incong \angle{b'}{a'}{c'} \OR \angle
bad \incong \angle{b'}{a'}{d'}$.

This shows that $\forall P,P'\ \forall a,b,c,d\from P\ \forall a',b',c',d'\from
P'\ (a \apart b,c,d \and a' \apart b',c',d' \and {c \sim_{ab,P} d} \and {c'
\sim_{a'b',P'} d'} \and \angle cad \incong \angle{c'}{a'}{d'} \imp \angle bac
\incong \angle{b'}{a'}{c'} \OR \angle bad \incong \angle{b'}{a'}{d'})$. \qed }

\theorem 4.30.

\item{(i)} $\forall^\text{cl} a,b,c\ \forall P\ \forall^\text{cl} a',b',d'\from
P\ \exists c'\from P\ (c' \sim_{b'a',P} d' \and \angle abc \cong
\angle{a'}{b'}{c'})$

\item{(ii)} $\forall P\ \forall a,b,c,d\from P\ (b \apart a \and c \sim_{ba,P}
d \imp (a \simapart_{bc,P} d \iff \angle abc \smaller \angle abd))$

\item{(iii)} $\forall P\ \forall a,b,c,d\from P\ (b \apart a \and c \sim_{ba,P}
d \imp (bc \apart bd \iff \angle abc \incong \angle abd))$

\indentedlayout{

\proof

(i)

Consider any contralinear points $a,b,c$, any plane $P$, and any contralinear
points $a',b',d'\from P$.

\ind Then $a \apart b$ and $a' \apart b'$,

\ind so by theorem~4.3(iv) choose the point $a^\dagger \sim_{b'} a'$ such that
$\seg{a^\dagger}{b'} \cong \seg ab$.

\ind Then $a^\dagger \in b'a' \liesin P$ and $d' \out b'a'=b'a^\dagger$.

\ind By theorem~4.15(iv) choose the point $c'$ such that $c'
\sim_{b'a^\dagger,P} d'$ and $\seg ac \cong \seg{a^\dagger}{c'}$ and $\C bc$.

\ind Then $\triangle abc \cong \triangle{a^\dagger}{b'}{c'}$ and $c' \in P$ and
$c' \sim_{b'a',P} d'$.

\ind By theorem~4.24(ii) (side-side-side) and theorem~2.62(iv) $\angle abc
\cong \angle{a^\dagger}{b'}{c'} \cong \angle{a'}{b'}{c'}$.

\ind Thus $\exists c'\from P\ (c' \sim_{b'a',P} d' \and \angle abc \cong
\angle{a'}{b'}{c'})$.

This shows that $\forall^\text{cl} a,b,c\ \forall P\ \forall^\text{cl} a',b',d'
\from P\ \exists c'\from P\ (c' \sim_{b'a',P} d' \and \angle abc \cong
\angle{a'}{b'}{c'})$.

\medbreak

(ii)

Consider any plane $P$ and any points $a,b,c,d\from P$ such that $b \apart a$
and $c \sim_{ba,P} d$.

\ind Then $c,d \out ba$, so $b \apart c,d$.

\ind Suppose $a \simapart_{bc,P} d$.

\iind Choose a point $e\from bc$ such that $\B(d,e,a)$.

\iind Then $e \in bc \liesin P$,

\iind so, since $d \out ba$, theorem~2.17(vii) gives $e \sim_{ba,P} d
\sim_{ba,P} c$.

\iind Then, since $bc \apart ba$ and $b \in bc,ba$ and $e,c \in bc$,
theorem~2.23(vi) gives $e \sim_b c$,

\iind so, by theorem~2.62(iv) and theorem~4.26, $\angle abc = \angle abe
\smaller \angle abd$.

\ind This shows that $a \simapart_{bc,P} d \imp \angle abc \smaller \angle
abd$.

\ind Conversely, suppose $\angle abc \smaller \angle abd$.

\iind By theorem~2.25 choose a line $l$ and points $e,f$ such that $a,e,f \in l$
and $\B(b,e,c)$ and $\B(b,f,d)$.

\iind Then $e \in bc \liesin P$ and $f \in bd \liesin P$;

\iind and $a \out bc = be$, so $e \out ba$, so $e \apart a$;

\iind and $a \out bd = bf$, so $f \out ba$, so $f \apart a$.

\iind Now,
$$\eqqalign\quad{
\angle abe &= \angle abc &\text{by theorem~2.62(v)}\cr
&\smaller \angle abd &\text{by hypothesis}\cr
&= \angle abf &\text{by theorem~2.62(v)}\cr
}$$

\iind so by theorem~4.19(ii) $e \apart f$.

\iind Thus we have shown $\apart\!(a,e,f)$, where $a,e,f \in l$,

\iind so by axiom~2.6 $\B(a,e,f) \OR \B(e,a,f) \OR \B(a,f,e)$.

\iind Suppose $\B(e,a,f)$.

\iiind Then
$$\eqqalign\quad{
c &\sim_{ba,P} e &\text{by theorem~2.17(vii), since $\B(b,e,c)$ and $c \out
ba$}\cr
&\simapart_{ba,P} f &\text{since $e,f \out ba$}\cr
&\sim_{ba,P} d &\text{by theorem~2.17(vii), since $\B(b,f,d)$ and $d \out
ba$}\cr
}$$

\iiind which contradicts the hypothesis $c \sim_{ba,P} d$.

\iind This rules out $\B(e,a,f)$.

\iind Suppose $\B(a,f,e)$.

\iiind Then, since $e \out ba$, theorem~4.26 gives $\angle abf \smaller
\angle abe$,

\iiind contrary to what was shown above.

\iind This rules out $\B(a,f,e)$.

\iind Hence the only possible case is $\B(a,e,f)$.

\iind Now, since $c \out ba$, we have $a \out bc = be$,

\iind so $b \out ae = ef$, so $f \out be = bc$,

\iind so $c \out bf = bd$, so $d \out bc$,

\iind so by theorem~2.17(vii) $a \simapart_{bc,P} f \sim_{bc,P} d$.

\ind This shows that $\angle abc \smaller \angle abd \imp a \simapart_{bc,P}
d$.

\ind Thus $a \simapart_{bc,P} d \iff \angle abc \smaller \angle abd$.

This shows that $\forall P\ \forall a,b,c,d\from P\ (b \apart a \and c
\sim_{ba,P} d \imp (a \simapart_{bc,P} d \iff \angle abc \smaller \angle abd))$.

\medbreak

(iii)

Consider any plane $P$ and any points $a,b,c,d\from P$ such that $b \apart a$
and $c \sim_{ba,P} d$.

\ind Then $c,d \out ba$, so $b \apart c,d$.

\ind Suppose $bc \apart bd$.

\iind Choose a point $a^*$ such that $\B(b,a^*,a)$.

\iind By theorem~4.11 choose points $c^*,d^*$ such that $\B(b,c^*,c)$ and
$\B(b,d^*,d)$ and $\seg b{c^*} \cong \seg b{d^*}$.

\iind Then by theorem~2.17(vii) $c^* \sim_{ba,P} c \sim_{ba,P} d \sim_{ba,P}
d^*$.

\iind Now, $bc \meets_b bd$,

\iind and $c^* \in bc$ but $c^* \apart b$,

\iind so $c^* \out bd$,

\iind but $d^* \in bd$,
\iind $c^* \apart d^*$,

\iind so by theorem~4.15(ii) $\seg{a^*}{c^*} \incong \seg{a^*}{d^*} \OR \seg
b{c^*} \incong \seg b{d^*}$,

\iind i.e., $\seg{a^*}{c^*} \incong \seg{a^*}{d^*}$,

\iind so, by definition of $\incong$ for angles, $\angle abc \incong \angle
abd$.

\ind This shows that $bc \apart bd \imp \angle abc \incong \angle abd$.

\ind Conversely, suppose $\angle abc \incong \angle abd$.

\iind Then $\angle abc \smaller \angle abd \OR \angle abd \smaller \angle abc$,

\iind so by part~(ii) $a \simapart_{bc,P} d \OR a \simapart_{bd,P} c$,

\iind so $d \out bc \OR c \out bd$,

\iind so $bc \apart bd$.

\ind This shows that $\angle abc \incong \angle abd \imp bc \apart bd$.

This shows that $\forall P\ \forall a,b,c,d\from P\ (b \apart a \and c
\sim_{ba,P} d \imp (bc \apart bd \iff \angle abc \incong \angle abd))$. \qed }

\theorem 4.31. (Supplementary angles)

\item{(i)} $\forall a,a^*,b,c,a',a^\dagger,b',c'\ (\B(a^*,b,a) \and
\B(a^\dagger,b',a') \and b \apart c \and b' \apart c' \and {\angle abc \smaller
\angle{a'}{b'}{c'}} \imp {\angle{a^*}bc \bigger
\angle{a^\dagger}{b'}{c'}})$

\item{(ii)} $\forall a,a^*,b,c,a',a^\dagger,b',c'\ (\B(a^*,b,a) \and
\B(a^\dagger,b',a') \and b \apart c \and b' \apart c' \and {\angle abc \cong
\angle{a'}{b'}{c'}} \imp {\angle{a^*}bc \cong
\angle{a^\dagger}{b'}{c'}})$

\indentedlayout{

\proof

(i)

Consider any points $a,a^*,b,c,a',a^\dagger,b',c'$ such that $\B(a^*,b,a)$ and
$\B(a^\dagger,b',a')$ and $b \apart c$ and $b' \apart c'$ and $\angle abc
\smaller \angle{a'}{b'}{c'}$.

\ind By theorem~4.11 choose points $d,d'$ such that $\B(b,d,a)$ and
$\B(b',d',a')$ and $\C bd$,

\ind and choose points $e,e'$ such that $\B(b,e,c)$ and $\B(b',e',c')$ and $\C
be$,

\ind and choose points $f,f'$ such that $\B(b,f,a^*)$ and $\B(b',f',a^\dagger)$
and $\C bf$.

\ind Then, by definition of $\smaller$ for angles, $\s de$.

\ind From $\B(a^*,b,a)$ and $\B(b,d,a)$, we have $\B_4(a^*,b,d,a)$,
so $\B(a^*,b,d)$,

\ind and hence, from $\B(b,f,a^*)$, this gives $\B_4(a^*,f,b,d)$,
so $\B(f,b,d)$.

\ind Similarly, $\B(f',b',d')$.

\ind An instance of axiom~4.7 is

\ind $\B(d,b,f) \and \B(d',b',f') \and \s de \imp \I db \OR \I bf \OR \s be \OR
\l fe$,

\ind which gives $\l fe$,

\ind and hence, by definition of $\smaller$ for angles, $\angle{a^*}bc \longer
\angle{a^\dagger}{b'}{c'}$.

This shows that $\forall a,a^*,b,c,a',a^\dagger,b',c'\ (\B(a^*,b,a) \and
\B(a^\dagger,b',a') \and b \apart c \and b' \apart c' \and \angle abc \smaller
\angle{a'}{b'}{c'} \imp {\angle{a^*}bc \bigger \angle{a^\dagger}{b'}{c'}})$.

\medbreak

(ii) follows by contraposition from (i). \qed }

\theorem 4.32. (Opposite angles)

\item{(i)} $\forall a,a^*,b,c,c^*\ (\B(a^*,b,a) \and \B(c^*,b,c) \imp \angle
abc \cong \angle{a^*}b{c^*})$

\item{(ii)} $\forall P\ \forall a,a^*,b,c,c^*\from P\ (\B(a^*,b,a) \and c
\simapart_{ba,P} c^* \imp (a \sim_{bc,P} c^* \iff \angle abc \smaller
\angle{a^*}b{c^*}))$

\item{(iii)} $\forall P\ \forall a,a^*,b,c,c^*\from P\ (\B(a^*,b,a) \and
c \simapart_{ba,P} c^* \imp (c^* \out bc \iff \angle abc \incong
\angle{a^*}b{c^*}))$

\item{(iv)} $\forall P\ \forall a,a^*,b,c,c^*\from P\ (\B(a^*,b,a) \and c
\simapart_{ba,P} c^* \and \angle abc \cong \angle{a^*}b{c^*} \imp \B(c^*,b,c))$

\indentedlayout{

\proof

(i)

Consider any points $a,a^*,b,c,c^*$ such that $\B(a^*,b,a)$ and $\B(c^*,b,c)$.

\ind An instance of theorem~4.31(ii) (supplementary angles) is

\ind $\B(a,b,a^*) \and \B(c^*,b,c) \and b \apart c \and b \apart a^* \and
\angle{a^*}bc \cong \angle cb{a^*} \imp \angle abc \cong \angle{c^*}b{a^*}$.

\ind Hence by theorem~4.19(i) $\angle abc \cong \angle{a^*}b{c^*}$.

This shows that $\forall a,a^*,b,c,c^*\ (\B(a^*,b,a) \and \B(c^*,b,c) \imp
\angle abc \cong \angle{a^*}b{c^*})$.

\medbreak

(ii)

Consider any plane $P$ and any points $a,a^*,b,c,c^*\from P$ such that
$\B(a^*,b,a)$ and $c \simapart_{ba,P} c^*$.

\ind Then $c,c^* \out ba$, so $c,c^* \apart b$.

\ind Choose a point $c^\dagger$ such that $\B(c^\dagger, b, c^*)$.

\ind Then $c^\dagger \in bc^* \liesin P$,

\ind and by theorem~2.17(viii) $c \simapart_{ba,P} c^* \simapart_{ba,P}
c^\dagger$,

\ind i.e., $c \sim_{ba,P} c^\dagger$.

\ind Suppose $a \sim_{bc,P} c^*$.

\iind Then $c^* \out bc$,

\iind so by theorem~2.17(viii) $a \sim_{bc,P} c^* \simapart_{bc,P} c^\dagger$,

\iind so by theorem~4.30(ii) and part~(i) $\angle abc \smaller
\angle ab{c^\dagger} \cong \angle{a^*}b{c^*}$.

\ind This shows that $a \sim_{bc,P} c^* \imp \angle abc \smaller
\angle{a^*}b{c^*}$.

\ind Conversely, suppose $\angle abc \smaller \angle{a^*}b{c^*}$.

\iind Then by part~(i) $\angle abc \smaller \angle{a^*}b{c^*} \cong \angle
ab{c^\dagger}$,

\iind so by theorem~4.30(ii) $a \simapart_{bc,P} c^\dagger$,

\iind so $c^\dagger \out bc$,

\iind so by theorem~2.17(viii) $c^\dagger \simapart_{bc,P} c^*$,

\iind so $a \sim_{bc,P} c^*$.

\ind This shows that $\angle abc \smaller \angle{a^*}b{c^*} \imp a \sim_{bc,P}
c^*$.

This shows that $\forall P\ \forall a,a^*,b,c,c^*\from P\ (\B(a^*,b,a) \and c
\simapart_{ba,P} c^* \imp (a \sim_{bc,P} c^* \iff \angle abc \smaller
\angle{a^*}b{c^*}))$.

\medbreak

(iii)

Consider any plane $P$ and any points $a,a^*,b,c,c^*\from P$ such that
$\B(a^*,b,a)$ and $c \simapart_{ba,P} c^*$.

\ind Then $c,c^* \out ba$, so $c,c^* \apart b$,

\ind so choose a point $c^\dagger$ such that $\B(c^\dagger,b,c^*)$.

\ind Then $c^\dagger \in bc^* \liesin P$,

\ind and by theorem~2.17(viii) $c \simapart_{ba,P} c^* \simapart_{ba,P}
c^\dagger$,

\ind i.e., $c \sim_{ba,P} c^\dagger$,

\ind so
$$\eqqalign\quad{
c^* \out bc
&\iff bc^* \apart bc &\cr
&\iff bc^\dagger \apart bc &\text{since $bc^*=bc^\dagger$}\cr
&\iff \angle abc \incong \angle ab{c^\dagger} &\text{by theorem~4.30(iii)}\cr
&\iff \angle abc \incong \angle{a^*}b{c^*} &\text{by part~(i).}\cr
}$$

This shows that $\forall P\ \forall a,a^*,b,c,c^*\from P\ (\B(a^*,b,a) \and c
\simapart_{ba,P} c^* \imp (c^* \out bc \iff \angle abc \incong
\angle{a^*}b{c^*}))$.

\medbreak

(iv)

Consider any plane $P$ and any points $a,a^*,b,c,c^*\from P$ such that
$\B(a^*,b,a)$ and $c \simapart_{ba,P} c^*$ and $\angle abc \cong
\angle{a^*}b{c^*}$.

\ind Then $c \out ba$, so $b \apart c$.

\ind By the contrapositive of part~(iii), $c^* \in bc$.

\ind Since $c \simapart_{ba,P} c^*$, choose a point $d\in ba$ such that
$\B(c^*,d,c)$.

\ind Then $d \in cc^* = bc$.

\ind Also, $bc \apart ba$,

\ind so $bc \meets_b ba$,

\ind so $d=b$,

\ind so $\B(c^*,b,c)$.

This shows that $\forall P\ \forall a,a^*,b,c,c^*\from P\ (\B(a^*,b,a) \and c
\simapart_{ba,P} c^* \and \angle abc \cong \angle{a^*}b{c^*} \imp \B(c^*,b,c))$.
\qed }

\theorem 4.33.

\item{(i)} $\forall^{\text{cl}} b_1,b_2,c_1\ \exists c_2,e\ (\B(b_1,e,b_2) \and
\B(c_1,e,c_2) \and \seg{b_1}{c_1} \cong \seg{b_2}{c_2} \and \seg{b_2}{c_1}
\cong \seg{b_1}{c_2})$

\item{(ii)} $\forall a,b_1,b_2,c\ (\B(a,b_1,b_2) \and c \out ab_1 \imp \angle
a{b_2}c \smaller \angle a{b_1}c)$

\item{(iii)} $\forall a,b_1,b_2,c\ (b_1 \sim_a b_2 \and c \out ab_1 \imp (\seg
a{b_1} \shorter \seg a{b_2} \iff \angle a{b_1}c \bigger \angle a{b_2}c))$

\indentedlayout{

\proof

(i)

Consider any contralinear points $b_1,b_2,c_1$.

\ind Choose the plane $P \equiv b_1b_2c_1$.

\ind Choose a point $a$ such that $\B(a,b_1,b_2)$, and a point $a^*$ such that
$\B(b_1,b_2,a^*)$.

\ind Then $a,a^* \in b_1b_2 \liesin P$,

\ind and $\B_4(a,b_1,b_2,a^*)$, so $\B(a,b_1,a^*)$ and $\B(a,b_2,a^*)$.

\ind Applying axiom~4.5 to $b_1,b_2,c_1$ and $b_2,b_1,c_1$, choose points
$e,c_2$ such that $e \in b_2b_1$ and $\B(c_1,e,c_2)$ and $\seg{b_1}c_1 \cong
\seg{b_2}{c_2}$ and $\seg{b_2}c_1 \cong \seg{b_1}{c_2}$.

\ind Then $e \in b_2b_1 \liesin P$ and $c_2 \in c_1e \liesin P$,

\ind and $\triangle{b_1}{b_2}c_1 \cong \triangle{b_2}{b_1}{c_2}$ and
$\triangle{b_1}c_1{c_2} \cong \triangle{b_2}{c_2}c_1$.

\ind Since $b_1,b_2,c_1$ are contralinear, $b_1c_1 \meets_{c_1} b_2c_1$,

\ind so since $c_2 \apart c_1$ this gives $c_2 \out
b_1c_1;b_2c_1$.~(1)

\ind Also, since $c_1 \out b_1b_2$, theorem~2.17(viii) gives $c_1
\simapart_{b_1b_2,P} c_2$, i.e., $c_1 \simapart_{b_1a,P} c_2$.

\ind Now, since $\triangle{b_1}{b_2}c_1 \cong \triangle{b_2}{b_1}{c_2}$, we have
$\angle{b_2}{b_1}{c_1} \cong \angle{b_1}{b_2}{c_2}$,

\ind so by theorem~4.31(ii) (supplementary angles) $\angle a{b_1}{c_1} \cong
\angle{a^*}{b_2}{c_2}$.~(2)

\ind Also, since $\triangle{b_1}{b_2}c_1 \cong \triangle{b_2}{b_1}{c_2}$, we
have $\angle{b_1}{b_2}{c_1} \cong \angle{b_2}{b_1}{c_2}$,~(3)

\ind so
$$\eqqalign\quad{
c_2 \out b_1c_1
&\iff \angle a{b_1}{c_1} \incong \angle{b_2}{b_1}{c_2}
&\text{by theorem~4.32(iii) (opposite angles)}\cr
&\iff \angle{a^*}{b_2}{c_2} \incong \angle{b_1}{b_2}{c_1}
&\text{by (2) and (3)}\cr
&\iff c_2 \out b_2c_1
&\text{by theorem~4.32(iii)}\cr
}$$

\ind and hence by (1) $c_2 \out b_1c_1,b_2c_1$,

\ind so $b_1,b_2 \out c_1c_2$,

\ind but $e \in c_1c_2$, so $e \apart b_1,b_2$.

\ind Thus we have $\apart\!(e,b_1,b_2)$, where $e,b_1,b_2$ are collinear,

\ind so by axiom~2.6 $\B(b_1,e,b_2) \OR \B(e,b_2,b_1) \OR \B(e,b_1,b_2)$.

\ind Suppose $\B(e,b_2,b_1)$.

\iind Note that $b_1 \out c_1c_2 = c_2e = c_1e$,

\iind so
$$\eqqalign\quad{
\angle{b_2}{c_2}{c_1} &= \angle{b_2}{c_2}e
&\text{by theorem~2.62(v), since $\B(c_1,e,c_2)$}\cr
&\smaller \angle{b_1}{c_2}e
&\text{by theorem~4.26, since $\B(e,b_2,b_1)$}\cr
&= \angle{b_1}{c_2}{c_1} &\text{by theorem~2.62(v), since $\B(c_1,e,c_2)$}\cr
&\cong \angle{b_2}{c_1}{c_2}
&\text{since $\triangle{b_1}c_1{c_2} \cong \triangle{b_2}{c_2}c_1$}\cr
&= \angle{b_2}{c_1}e &\text{by theorem~2.62(v), since $\B(c_1,e,c_2)$}\cr
&\smaller \angle{b_1}{c_1}e &\text{by theorem~4.26, since $\B(e,b_2,b_1)$}\cr
&= \angle{b_1}{c_1}{c_2} &\text{by theorem~2.62(v), since $\B(c_1,e,c_2)$}\cr
&= \angle{b_2}{c_2}{c_1}
&\text{since $\triangle{b_1}c_1{c_2} \cong \triangle{b_2}{c_2}c_1$}\cr
}$$

\iind which is a contradiction.

\ind This rules out $\B(e,b_2,b_1)$.

\ind Similarly we rule out $\B(e,b_1,b_2)$.

\ind Thus the only possible case is $\B(b_1,e,b_2)$.

\ind Thus $\exists c_2,e\ (\B(b_1,e,b_2) \and \B(c_1,e,c_2) \and
\seg{b_1}c_1 \cong \seg{b_2}{c_2} \and \seg{b_2}c_1 \cong \seg{b_1}{c_2})$.

This shows that $\forall^{\text{cl}} b_1,b_2,c_1\ \exists c_2,e\ (\B(b_1,e,b_2)
\and \B(c_1,e,c_2) \and \seg{b_1}{c_1} \cong \seg{b_2}{c_2} \and \seg{b_2}{c_1}
\cong \seg{b_1}{c_2})$.

\medbreak

(ii)

Consider any points $a,b_1,b_2,c$ such that $\B(a,b_1,b_2)$ and $c \out ab_1$.

\ind Since $c \out ab_1=b_1b_2$, the points $b_1,b_2,c$ are contralinear.

\ind Choose the plane $P \equiv b_1b_2c$.

\ind By part~(i) choose points $c^*,e$ such that $\B(b_1,e,b_2)$ and
$\B(c,e,c^*)$ and $\seg{b_1}c \cong \seg{b_2}{c^*}$ and $\seg{b_2}c \cong
\seg{b_1}{c^*}$.

\ind Then $a,e \in b_1b_2 \liesin P$ and $c^* \in ce \liesin P$.

\ind Since $c \out b_1b_2$ and $e \in b_1b_2$, theorem~1.14(i) gives $c^* \out
b_1b_2$,

\ind so $b_2 \out b_1c^*$,

\ind and $c \simapart_{b_1b_2,P} c^*$.

\ind Since $c \out ab_1=b_1e$, we have $b_1 \out ce = cc^*$, so $c \out b_1c^*$.

\ind So
$$\eqqalign\quad{
b_2 &\sim_{b_1c^*,P} e
&\text{by theorem~2.17(vii), since $\B(b_1,e,b_2)$ and $b_2 \out b_1c^*$}\cr
&\sim_{b_1c^*,P} c
&\text{by theorem~2.17(vii), since $\B(c,e,c^*)$ and $c \out b_1c^*$}\cr
}$$

\ind and hence
$$\eqqalign\quad{
\angle a{b_2}c &= \angle{b_1}{b_2}c
&\text{by theorem~2.62(v), since $\B(a,b_1,b_2)$}\cr
&\cong \angle{b_2}{b_1}{c^*}
&\text{since $\triangle{b_1}{b_2}c \cong \triangle{b_2}{b_1}{c^*}$}\cr
&\smaller \angle a{b_1}c
&\text{by theorem~4.32(ii), since $\B(a,b_1,b_2)$ and $c \simapart_{b_1b_2,P}
c^*$.}\cr
}$$

This shows that $\forall a,b_1,b_2,c\ (\B(a,b_1,b_2) \and c \out ab_1 \imp
\angle a{b_2}c \smaller \angle a{b_1}c)$.

\medbreak

(iii)

Consider any points $a,b_1,b_2,c$ such that $b_1 \sim_a b_2$ and $c \out ab_1$.

\ind Suppose $\seg a{b_1} \shorter \seg a{b_2}$.

\iind Then by theorem~4.3(v) $\B(a,b_1,b_2)$,

\iind so by part~(ii) $\angle a{b_1}c \bigger \angle a{b_2}c$.

\ind This shows that $\seg a{b_1} \shorter \seg a{b_2} \imp \angle a{b_1}c
\bigger \angle a{b_2}c$.

\ind Conversely suppose $\angle a{b_1}c \bigger \angle a{b_2}c$.

\iind Then by theorem~4.18(iii) $\angle a{b_1}c \apart \angle a{b_2}c$,

\iind so by theorem~2.62(ii) $b_1 \apart b_2$,

\iind so $\apart\!(a,b_1,b_2)$, where $a,b_1,b_2$ are collinear,

\iind so by axiom~2.6 $\B(b_1,a,b_2) \OR \B(a,b_1,b_2) \OR \B(a,b_2,b_1)$.

\iind But theorem~2.23(iv) gives $\NOT\B(b_1,a,b_2)$.

\iind Suppose $\B(a,b_2,b_1)$.

\iiind Then $c \out ab_1 = ab_2$,

\iiind so by part~(ii) $\angle a{b_1}c \smaller \angle a{b_2}c$,

\iiind contrary to hypothesis.

\iind This rules out $\B(a,b_2,b_1)$.

\iind Thus the only possible case is $\B(a,b_1,b_2)$,

\iind so by theorem~4.3(ii) $\seg a{b_1} \shorter \seg a{b_2}$.

\ind This shows that $\angle a{b_1}c \bigger \angle a{b_2}c \imp \seg a{b_1}
\shorter \seg a{b_2}$.

This shows that $\forall a,b_1,b_2,c\ (b_1 \sim_a b_2 \and c \out ab_1 \imp
(\seg a{b_1} \shorter \seg a{b_2} \iff \angle a{b_1}c \bigger \angle a{b_2}c))$.
\qed }

\theorem 4.34. (Angle-side-angle)

\item{(i)} $\forall^\text{cl}a,b,c\ \forall^\text{cl}a',b',c'\ (\s ac \imp
\s ab \OR \angle bac \incong \angle{b'}{a'}{c'} \OR \angle abc \smaller
\angle{a'}{b'}{c'})$

\item{(ii)} $\forall^\text{cl}a,b,c\ \forall^\text{cl}a',b',c'\ (\triangle
abc \incong \triangle{a'}{b'}{c'} \imp \I ab \OR \angle bac \incong
\angle{b'}{a'}{c'} \OR \angle abc \incong \angle{a'}{b'}{c'})$

\item{(iii)} $\forall^\text{cl}a,b,c\ \forall^\#a',b',c'\ (\I ab \imp \I ac
\OR \angle bac \incong \angle{b'}{a'}{c'} \OR \angle abc \incong
\angle{a'}{b'}{c'})$

\item{(iv)} $\forall^\text{cl}a,b,c\ \forall^\text{cl}a',b',c'\ (\C ab \and
\angle bac \cong \angle{b'}{a'}{c'} \and \angle abc \cong \angle{a'}{b'}{c'}
\imp \triangle abc \cong \triangle{a'}{b'}{c'})$

\item{(v)} $\forall^\text{cl}a,b,c\ \forall^\#a',b',c'\ (\C ac \and
\angle bac \cong \angle{b'}{a'}{c'} \and \angle abc \cong
\angle{a'}{b'}{c'} \imp \triangle abc \cong \triangle{a'}{b'}{c'})$

\indentedlayout{

\proof

(i)

Consider any contralinear points $a,b,c$ and any contralinear points $a',b',c'$
such that $\s ac$.

\ind By theorem~4.3(iv) choose the point $b^*$ such that $b \sim_a b^*$ and
$\seg{a'}{b'} \cong \seg a{b^*}$,

\ind and choose a point $c^*$ such that $c \sim_a c^*$ and $\seg{a'}{c'} \cong
\seg a{c^*}$.

\ind Then $b \out ac = ac^*$, so $c^* \out ab$, so $c^* \apart a,b$.

\ind Now, $\s ac \cong \seg a{c^*}$,

\ind so by theorem~4.3(v) $\B(a,c,c^*)$,

\ind so by theorem~4.26 $\angle abc \smaller \angle ab{c^*}$,

\ind so $\angle abc \smaller \angle{a'}{b'}{c'} \OR \angle{a'}{b'}{c'} \smaller
\angle a{b^*}{c^*} \OR \angle a{b^*}{c^*} \smaller \angle
ab{c^*}$.

\ind Suppose $\angle{a'}{b'}{c'} \smaller \angle a{b^*}{c^*}$.

\iind Then by theorem~4.27(iii) $\triangle a{b^*}{c^*} \incong
\triangle{a'}{b'}{c'}$

\iind so by theorem~4.27(iv) $\seg a{b^*} \incong \seg{a'}{b'}
\OR \seg a{c^*} \incong \seg{a'}{c'} \OR \angle{b^*}a{c^*} \incong
\angle{b'}{a'}{c'}$,

\iind i.e, $\angle{b^*}a{c^*} \incong \angle{b'}{a'}{c'}$,

\iind which by theorem~2.62(iv) may be rewritten as $\angle bac \incong
\angle{b'}{a'}{c'}$.

\ind This shows that $\angle{a'}{b'}{c'} \smaller \angle a{b^*}{c^*}
\imp \angle bac \incong \angle{b'}{a'}{c'}$.

\ind Suppose $\angle a{b^*}{c^*} \smaller \angle ab{c^*}$.

\iind By theorem~4.33(ii) $\seg a{b^*} \longer \seg ab$,

\iind so $\seg ab \shorter \seg a{b^*} \cong \seg{a'}{b'}$.

\ind This shows that $\angle a{b^*}{c^*} \smaller \angle ab{c^*}
\imp \s ab$.

\ind Combining the three cases, $\s ab \OR \angle bac \incong \angle{b'}{a'}{c'}
\OR \angle abc \smaller \angle{a'}{b'}{c'}$.

This shows that $\forall^\text{cl}a,b,c\ \forall^\text{cl}a',b',c'\ (\s ac \imp
\s ab \OR \angle bac \incong \angle{b'}{a'}{c'} \OR \angle abc \smaller
\angle{a'}{b'}{c'})$.

\medbreak

(ii)

Consider any contralinear points $a,b,c$ and any contralinear points $a',b',c'$.

\ind By part~(i) $\s ac \imp \s ab \OR \angle bac \incong \angle{b'}{a'}{c'}
\OR \angle abc \smaller \angle{a'}{b'}{c'}$,

\ind and likewise, swapping primed and unprimed variables, \newline
$\seg{a'}{c'} \shorter \seg ac \imp \seg{a'}{b'} \shorter \seg ab \OR
\angle{b'}{a'}{c'} \incong \angle bac \OR \angle{a'}{b'}{c'} \smaller \angle
abc$.

\ind By part~(i), swapping $a,a' \leftrightarrow b, b'$, \newline
$\s bc \imp \s ba \OR \angle abc \incong \angle{a'}{b'}{c'} \OR \angle bac
\smaller \angle{b'}{a'}{c'}$,

\ind and likewise, but swapping primed and unprimed variables, \newline
$\seg{b'}{c'} \shorter \seg bc \imp \seg{b'}{a'} \shorter \seg ba \OR
\angle{a'}{b'}{c'} \incong \angle abc \OR \angle{b'}{a'}{c'} \smaller \angle
bac$.

\ind From all these, $\triangle abc \incong \triangle{a'}{b'}{c'} \imp \I ab
\OR \angle bac \incong \angle{b'}{a'}{c'} \OR \angle abc \incong
\angle{a'}{b'}{c'}$.

This shows that $\forall^\text{cl}a,b,c\ \forall^\text{cl}a',b',c'\ (\triangle
abc \incong \triangle{a'}{b'}{c'} \imp \I ab \OR \angle bac \incong
\angle{b'}{a'}{c'} \OR \angle abc \incong \angle{a'}{b'}{c'})$.

\medbreak

(iii)

Consider any contralinear points $a,b,c$ and any separate points $a',b',c'$ such
that $\I ab$.

\ind By theorem~4.3(iv) choose the point $b^*$ such that $b \sim_a b^*$ and
$\seg{a'}{b'} \cong \seg a{b^*}$.

\ind Then $\seg ab \incong \seg a{b^*}$,

\ind so, since $c \out ab$, theorem~4.33(iii) gives $\angle abc \incong \angle
a{b^*}c$,

\ind so $\angle abc \incong \angle{a'}{b'}{c'} \OR \angle{a'}{b'}{c'}
\incong \angle a{b^*}c$.

\ind Suppose $\angle{a'}{b'}{c'} \incong \angle a{b^*}c$.

\iind By theorem~4.24(i) (side-side-side) $\seg a{b^*} \incong \seg{a'}{b'} \OR
\seg{b^*}c \incong \seg{b'}{c'} \OR \I ac$.

\iind Recall that $\seg a{b^*} \cong \seg{a'}{b'}$.

\iind Suppose $\seg{b^*}c \incong \seg{b'}{c'}$.

\iiind By theorem~4.25(i) $\seg a{b^*} \incong \seg{a'}{b'} \OR \I ac \OR
\angle{b^*}ac \incong \angle{b'}{a'}{c'}$,

\iiind But, since $b \sim_a b^*$, theorem~2.62(iv) gives $\angle bac =
\angle{b^*}ac$,

\iiind so in fact $\I ac \OR \angle bac \incong \angle{b'}{a'}{c'}$.

\iind This shows that $\seg{b^*}c \incong \seg{b'}{c'} \imp \I ac \OR \angle
bac \incong \angle{b'}{a'}{c'}$.

\iind Hence $\I ac \OR \angle bac \incong \angle{b'}{a'}{c'}$.

\ind This shows that $\angle{a'}{b'}{c'} \incong \angle a{b^*}c \imp
\I ac \OR \angle bac \incong \angle{b'}{a'}{c'}$.

\ind Hence $\I ac \OR \angle bac \incong \angle{b'}{a'}{c'} \OR
\angle abc \incong \angle{a'}{b'}{c'}$.

This shows that $\forall^\text{cl}a,b,c\ \forall^\#a',b',c'\ (\I ab \imp \I ac
\OR \angle bac \incong \angle{b'}{a'}{c'} \OR \angle abc \incong
\angle{a'}{b'}{c'})$.

\smallbreak

(iv) follows from (ii) by contraposing.

\medbreak

(v)

Consider any contralinear points $a,b,c$ and any points $a',b',c'$ such that
$\apart\!(a',b',c')$ and $\C ac$ and $\angle bac \cong \angle{b'}{a'}{c'}$ and
$\angle abc \cong \angle{a'}{b'}{c'}$.

\ind By part~(iii) $\C ab$,

\ind so by theorem~4.25(ii) (side-angle-side) $\triangle abc \cong
\triangle{a'}{b'}{c'}$.

This shows that $\forall^\text{cl}a,b,c\ \forall^\#a',b',c'\ (\C ac \and \angle
bac \cong \angle{b'}{a'}{c'} \and \angle abc \cong \angle{a'}{b'}{c'} \imp
{\triangle abc \cong \triangle{a'}{b'}{c'}})$. \qed }

\theorem 4.35.
$$\eqalign{
\forall^\text{cl} a,b,c\ \forall^\text{cl} a',b',c'\ (&\angle bac \smaller
\angle{b'}{a'}{c'} \ \iff\ \cr
&\exists d,e,d',e',f'\ (\B(a,d,b) \and \B(a,e,c) \and
\B(a',d',b') \and \B(a',f',c') \and \kern-5pt\cr
&\phantom{\exists d,e,d',e',f'\ \;}\B(d',e',f') \and \C ad \and \C ae \and \C
de))
}$$

\indentedlayout{

\proof

Consider any contralinear points $a,b,c$ and any contralinear points $a',b',c'$.

\ind Suppose $\exists d,e,d',e',f'\ (\B(a,d,b) \and \B(a,e,c) \and \B(a',d',b')
\and \B(a',f',c') \and \B(d',e',f') \and \C ad \and \C ae \and \C de)$.

\iind Choose such points $d,e,d',e',f'$.

\iind Then $\triangle dae \cong \triangle{d'}{a'}{e'}$.

\iind Now, $a \apart d,e$ and $a' \apart d',f'$, so by theorem~4.4(v) $a' \apart
e'$.

\iind Also, $b' \out a'c' = a'f'$,

\iind so $f' \out a'b' = a'd'$,

\iind so
$$\eqqalign\quad{
\angle bac &= \angle dae &\text{by theorem~2.62(v)}\cr
&\cong \angle{d'}{a'}{e'} &\text{by theorem~4.24(ii) (side-side-side)}\cr
&\smaller \angle{d'}{a'}{f'} &\text{by theorem~4.26}\cr
&= \angle{b'}{a'}{c'} &\text{by theorem~2.62(v).}\cr
}$$

\ind This shows that $\exists d,e,d',e',f'\ (\B(a,d,b) \and \B(a,e,c) \and
\B(a',d',b') \and \B(a',f',c') \and \B(d',e',f') \and \C ad \and \C ae \and \C
de) \ \imp\ \angle bac \smaller \angle{b'}{a'}{c'}$.

\ind Conversely, suppose $\angle bac \smaller \angle{b'}{a'}{c'}$.

\iind Choose a plane $P \equiv a'b'c'$.

\iind By theorem~4.11 choose points $d,d'$ such $\B(a,d,b)$ and $\B(a',d',b')$
and $\C ad$.

\iind Then $d' \in a'b' \liesin P$.

\iind Since $c' \out a'b' = a'd'$, by theorem~2.17(i) choose a point $c^*$ such
that $c' \simapart_{a'd',P} c^*$.

\iind Then $c^* \in P$ and $c^* \out a'd'$.

\iind Also, $c \out ab = ad$,

\iind so by axiom~4.5 (applied to $a,d,c$ and $a',d',c^*$) choose points
$e^\dagger,c^\dagger$ such that $e^\dagger \in a'd'$ and
$\B(c^*,e^\dagger,c^\dagger)$ and $\seg ac \cong \seg{a'}{c^\dagger}$ and $\seg
dc \cong \seg{d'}{c^\dagger}$.

\iind Then $e^\dagger \in a'd' \liesin P$ and $c^\dagger \in c^*e^\dagger
\liesin P$.

\iind Since $c^* \out a'd'$ theorem~2.17(viii) gives $c^\dagger
\simapart_{a'd',P} c^* \simapart_{a'd',P} c'$,

\iind i.e., $c^\dagger \sim_{a'd',P} c'$,

\iind so by theorem~2.25 (applied to $P$ and $a',c^\dagger,d',c'$) choose a line
$l$ and points $e',f'$ such that $d',e',f' \in l$ and $\B(a',e',c^\dagger)$ and
$\B(a',f',c')$.

\iind Then $e' \in a'c^\dagger \liesin P$ and $f' \in a'c' \liesin P$.

\iind But since $c^\dagger,c' \out a'd'$ we have $d' \out a'c^\dagger = a'e'$
and $d' \out a'c'=a'f'$,

\iind so $a' \out d'e' = l$ and $e',f' \out a'd'$,

\iind so $e',f' \apart a',d'$.

\iind By theorem~4.3(iv) choose the point $e$ such that $c \sim_a e$ and $\C
ae$.

\iind Then, using theorem~4.3(ii), $\seg ae \cong \seg{a'}{e'} \shorter
\seg{a'}{c^\dagger} \cong \seg ac$,

\iind so since $c \sim_a e$ theorem~4.3(v) gives $\B(a,e,c)$.

\iind Since $\seg dc \cong \seg{d'}{c^\dagger}$, theorem~4.10(iv) gives $\C
de$,

\iind so $\triangle dae \cong \triangle{d'}{a'}{e'}$,

\iind and since $\angle bac \smaller \angle{b'}{a'}{c'}$ the definition of
$\smaller$ gives $\I ad \OR \seg ae \incong \seg{a'}{f'} \OR \seg de \shorter
\seg{d'}{f'}$,

\iind so $\seg{a'}{e'} \incong \seg{a'}{f'} \OR \seg{d'}{e'} \shorter
\seg{d'}{f'}$,

\iind so by theorem~4.2(ii) $e' \apart f'$.

\iind Thus we have $\apart\!(d',e',f')$, where $d',e',f' \in l$,

\iind so by axiom~2.6 $\B(d',e',f') \OR \B(e',f',d') \OR \B(f',d',e')$.

\iind Suppose $\B(e',f',d')$.

\iiind Then
$$\eqqalign\ {
\angle{b'}{a'}{c'} &= \angle{d'}{a'}{f'}
&\text{by theorem~2.62(v)} \cr
&\smaller \angle{d'}{a'}{e'}
&\text{by theorem~4.26, since $a' \out l$} \cr
&\cong \angle dae
&\text{by theorem~4.24(ii), since $\triangle dae \cong
\triangle{d'}{a'}{e'}$}\cr
&= \angle bac &\text{by theorem~2.62(v),} \cr
}$$

\iiind contrary to the hypothesis that $\angle bac \smaller \angle{b'}{a'}{c'}$.

\iind This rules out $\B(e',f',d')$.

\iind Suppose $\B(f',d',e')$.

\iiind Then $e' \simapart_{a'd',P} f'$,

\iiind but
$$\eqqalign\quad{
e' &\sim_{a'd',P} c^\dagger
&\text{by theorem~2.17(vii), since $\B(a',e',c^\dagger)$ and $e' \out
a'd'$}\cr
&\sim_{a'd',P} c' &\text{shown above}\cr
&\sim_{a'd',P} f' &\text{by theorem~2.17(vii), since $\B(a',f',c')$ and $f'
\out a'd'$,}\cr
}$$

\iiind which is a contradiction.

\iind This rules out $\B(f',d',e')$.

\iind Thus the only possible case is $\B(d',e',f')$.

\iind Thus $\exists d,e,d',e',f'\ (\B(a,d,b) \and \B(a,e,c) \and \B(a',d',b')
\and \B(a',f',c') \and \B(d',e',f') \and \C ad \and \C ae \and \C de)$.

\ind This shows that $\angle bac \smaller \angle{b'}{a'}{c'}\ \imp\ \exists
d,e,d',e',f'\ (\B(a,d,b) \and \B(a,e,c) \and \B(a',d',b') \and \B(a',f',c') \and
\B(d',e',f') \and \C ad \and \C ae \and \C de)$.

This proves the theorem. \qed }

\subhead{4.3. Acute, obtuse and right angles}

\defn For any angle $\angle abc$,
$$\eqalignno{
\angle abc \text{ is \i{acute}\quad iff\quad}
&\exists a^*\ (\B(a,b,a^*) \and \angle abc \smaller \angle{a^*}bc) &\text{(a)}
\cr
\text{iff\quad}&\forall a^*\ (\B(a,b,a^*) \imp \angle abc \smaller
\angle{a^*}bc) &\text{(b)} \cr
\text{iff\quad}&\exists c^*\ (\B(c,b,c^*) \and \angle abc \smaller \angle
ab{c^*}) &\text{(c)} \cr
\text{iff\quad}&\forall c^*\ (\B(c,b,c^*) \imp \angle abc \smaller \angle
ab{c^*}) &\text{(d)}
}$$
$$\eqalignno{
\angle abc \text{ is \i{obtuse}\quad iff\quad}
&\exists a^*\ (\B(a,b,a^*) \and \angle abc \bigger \angle{a^*}bc) &\text{(a)}
\cr
\text{iff\quad}&\forall a^*\ (\B(a,b,a^*) \imp \angle abc \bigger \angle{a^*}bc)
&\text{(b)} \cr
\text{iff\quad}&\exists c^*\ (\B(c,b,c^*) \and \angle abc \bigger \angle
ab{c^*}) &\text{(c)} \cr
\text{iff\quad}&\forall c^*\ (\B(c,b,c^*) \imp \angle abc \bigger \angle
ab{c^*}) &\text{(d)}
}$$
$$\eqalignno{
\angle abc \text{ is \i{right}\quad iff\quad}
&\exists a^*\ (\B(a,b,a^*) \and \angle abc \cong \angle{a^*}bc) &\text{(a)} \cr
\text{iff\quad}&\forall a^*\ (\B(a,b,a^*) \imp \angle abc \cong \angle{a^*}bc)
&\text{(b)} \cr
\text{iff\quad}&\exists c^*\ (\B(c,b,c^*) \and \angle abc \cong \angle ab{c^*})
&\text{(c)} \cr
\text{iff\quad}&\forall c^*\ (\B(c,b,c^*) \imp \angle abc \cong \angle ab{c^*})
&\text{(d)}
}$$

\theorem 4.36.

\item{(i)} The four conditions for an acute angle are equivalent.

\item{(ii)} The four conditions for an obtuse angle are equivalent.

\item{(iii)} The four conditions for a right angle are equivalent.

\indentedlayout{

\proof

(i)

Consider any angle $\angle abc$.

\ind Suppose $\exists a^*\ (\B(a,b,a^*) \and \angle abc \smaller
\angle{a^*}bc)$, i.e., condition~(a).

\iind Choose such a point $a^*$.

\iind Consider any point $a^\dagger$ such that $\B(a,b,a^\dagger)$.

\iiind Then $a^* \sim_b a^\dagger$,

\iiind so by theorem~2.61(x) $\halfline b{a^*} = \halfline b{a^\dagger}$,

\iiind so $\angle abc \smaller \angle{a^*}bc = \angle{a^\dagger}bc$.

\iind This shows that $\forall a^\dagger\ (\B(a,b,a^\dagger) \imp \angle abc
\smaller \angle{a^\dagger}bc)$, i.e., condition~(b).

\ind This shows that condition~(a) $\imp$ condition~(b).

\ind Suppose $\forall a^*\ (\B(a,b,a^*) \imp \angle abc \smaller
\angle{a^*}bc)$, i.e., condition~(b).

\iind Choose points $a^*,c^*$ such that $\B(a,b,a^*)$ and $\B(c,b,c^*)$.

\iind Then, by condition~(b) and theorem~4.32(i) (opposite angles), $\angle abc
\smaller \angle{a^*}bc \cong \angle ab{c^*}$,

\iind Thus $\exists c^*\ (\B(c,b,c^*) \and \angle abc \smaller \angle ab{c^*})$,
i.e., condition~(c).

\ind This shows that condition~(b) $\imp$ condition~(c).

\ind Suppose $\exists c^*\ (\B(c,b,c^*) \and \angle abc \smaller \angle
ab{c^*})$, i.e., condition~(c).

\iind Choose such a point $c^*$.

\iind Consider any point $c^\dagger$ such that $\B(c,b,c^\dagger)$.

\iiind Then $c^* \sim_b c^\dagger$,

\iiind so by theorem~2.61(x) $\halfline b{c^*} = \halfline b{c^\dagger}$,

\iiind so $\angle abc \smaller \angle ab{c^*} = \angle ab{c^\dagger}$.

\iind This shows that $\forall c^\dagger\ (\B(c,b,c^\dagger) \imp \angle abc
\smaller \angle ab{c^\dagger})$, i.e., condition~(d).

\ind This shows that condition~(c) $\imp$ condition~(d).

\ind Suppose $\forall c^*\ (\B(c,b,c^*) \imp \angle abc \smaller \angle
ab{c^*})$, i.e., condition~(d).

\iind Choose points $a^*,c^*$ such that $\B(a,b,a^*)$ and $\B(c,b,c^*)$.

\iind Then, by condition~(d) and theorem~4.32(i) (opposite angles), $\angle abc
\smaller \angle ab{c^*} \cong \angle{a^*}bc$.

\iind Thus $\exists a^*\ (\B(a,b,a^*) \and \angle abc \smaller \angle{a^*}bc)$,
i.e., condition~(a).

\ind This shows that condition~(d) $\imp$ condition~(a).

This shows that conditions~(a)--(d) are equivalent, for all angles.

\medskip

(ii) and (iii) are proved similarly. \qed }

\theorem 4.37.

\item{(i)} $\forall\angle abc,\angle def\ (\angle abc \isright \imp (\angle def
\acute \iff \angle def \smaller \angle abc))$

\item{(ii)} $\forall\angle abc,\angle def\ (\angle abc \isright \imp (\angle def
\obtuse \iff \angle def \longer \angle abc))$

\item{(iii)} $\forall\angle abc,\angle def\ (\angle abc \isright \imp (\angle
def \isright \iff \angle def \cong \angle abc))$

\item{(iv)} $\forall\angle abc,\angle def\ (\angle abc \acute \and \angle def
\obtuse \imp \angle abc \smaller \angle def)$

\item{(v)} $\forall\angle abc\ (\angle abc \isright \iff \NOT\, \angle abc
\acute \and \NOT\, \angle abc \obtuse)$

\item{(vi)} $\forall\angle abc,\angle def\ (\angle abc \acute \imp \angle abc
\smaller \angle def \OR \angle def \acute)$

\item{(vii)} $\forall\angle abc,\angle def\ (\angle abc \obtuse \imp \angle
abc \bigger \angle def \OR \angle def \obtuse)$

\item{(viii)} $\forall\angle abc,\angle def\ (\angle abc \smaller \angle def
\imp \angle abc \acute \OR \angle def \obtuse)$

\item{(ix)} $\forall\angle abc,\angle def\ (\angle abc \acute \and \angle
abc \cong \angle def \imp \angle def \acute)$

\item{(x)} $\forall\angle abc,\angle def\ (\angle abc \obtuse \and \angle
abc \cong \angle def \imp \angle def \obtuse)$

\item{(xi)} $\forall\angle abc,\angle def\ (\angle abc \isright \and \angle
abc \cong \angle def \imp \angle def \isright)$

\item{(xii)} $\forall^\# a,b\ \angle aba \acute$

\item{(xiii)} $\forall a,b,a^*\ (\B(a,b,a^*) \imp \angle ab{a^*} \obtuse)$

\item{(xiv)} $\forall a,b,a^*,c\ (\B(a,b,a^*) \and b \apart c \imp (\angle abc
\acute \iff \angle{a^*}bc \obtuse))$

\item{(xv)} $\forall\angle abc\ (\angle abc \isright \imp a,b,c \cl)$

\indentedlayout{

\proof

(i)

Consider any right angle $\angle abc$ and any angle $\angle def$.

\ind Choose points $a^*,d^*$ such that $\B(a,b,a^*)$ and $\B(d,e,d^*)$.

\ind Since $\angle abc$ is right, $\angle abc \cong \angle{a^*}bc$.

\ind Suppose $\angle def$ is acute.

\iind Then $\angle def \smaller \angle{d^*}ef$,

\iind so $\angle def \smaller \angle abc \OR \angle abc \smaller \angle{d^*}ef$,

\iind which by theorem~4.31(i) (supplementary angles) may be rewritten $\angle
def \smaller \angle abc \OR \angle{a^*}bc \bigger \angle def$,

\iind which simplifies to $\angle def \smaller \angle abc$.

\ind This shows that $\angle def \acute \imp \angle def \smaller \angle
abc$.

\ind Conversely suppose $\angle def \smaller \angle abc$.

\iind By theorem~4.31(i) (supplementary angles) $\angle{d^*}ef \bigger
\angle{a^*}bc$,

\iind so, since $\angle abc$ is right, $\angle def \smaller \angle abc \cong
\angle{a^*}bc \smaller \angle{d^*}ef$,

\iind so $\angle def \acute$.

\ind This shows that $\angle def \smaller \angle abc \imp \angle def \acute$.

This shows that $\forall\angle abc,\angle def\ (\angle abc \isright \imp (\angle
def \acute \iff \angle def \smaller \angle abc))$.

\medbreak

(ii) is proved like (i), with the direction of $\smaller$ reversed.

\medbreak

(iii)

Consider any right angle $\angle abc$ and any angle $\angle def$.

\ind Choose points $a^*,d^*$ such that $\B(a,b,a^*)$ and $\B(d,e,d^*)$.

\ind Suppose $\angle def$ is right.

\iind Then
$$\hskip-9pt\eqqalign{}{
\angle abc \smaller \angle def
&\iff \angle{a^*}bc \smaller \angle{d^*}ef
&\text{since $\angle abc$ and $\angle def$ are right}\cr
&\iff \angle abc \bigger \angle def
&\text{by theorem~4.31(i) (supplementary angles)}\cr
}$$

\iind so $\angle abc \cong \angle def$.

\ind This shows that $\angle def \isright \imp \angle def \cong \angle abc$.

\ind Conversely suppose $\angle def \cong \angle abc$.

\iind Then
$$\eqqalign\quad{
\angle def &\cong \angle abc &\cr
&\cong \angle{a^*}bc &\text{since $\angle abc$ is right}\cr
&\cong \angle{d^*}ef &\text{by theorem~4.31(ii) (supplementary angles)}\cr
}$$

\iind so $\angle def \isright$.

\ind This shows that $\angle def \smaller \angle abc \imp \angle def
\isright$.

This shows that $\forall\angle abc,\angle def\ (\angle abc \isright \imp (\angle
def \isright \iff \angle def \cong \angle abc))$.

\medbreak

(iv)

Consider any acute angle $\angle abc$ and any obtuse angle $\angle def$.

\ind Choose points $a^*,d^*$ such that $\B(a^*,b,a)$ and $\B(d^*,e,d)$.

\ind Then $\angle abc \smaller \angle{a^*}bc$,

\ind so $\angle abc \smaller \angle def \OR \angle def \smaller \angle{d^*}ef
\OR \angle{d^*}ef \smaller \angle{a^*}bc$;

\ind but we know $\angle def \bigger \angle{d^*}ef$,

\ind and by theorem~4.31(i) $\angle{d^*}ef \smaller \angle{a^*}bc \imp \angle
def \bigger \angle abc$;

\ind so in any case $\angle abc \smaller \angle def$.

This shows that $\forall\angle abc,\angle def\ (\angle abc \acute \and \angle
def \obtuse \imp \angle abc \smaller \angle def)$.

\medbreak

(v)

Consider any angle $\angle abc$.

\ind Choose a point $a^*$ such that $\B(a,b,a^*)$.

\ind Then
$$\eqalign{
\angle abc \isright &\iff \angle abc \cong \angle{a^*}bc \cr
&\iff \angle abc \biggereq \angle{a^*}bc \and \angle abc \smallereq \angle
{a^*}bc\cr
&\iff \NOT\, \angle abc \acute \and \NOT\, \angle abc \obtuse.
}$$

This shows that $\forall\angle abc\ (\angle abc \isright \iff \NOT\, \angle abc
\acute \and \NOT\, \angle abc \obtuse)$.

\medbreak

(vi)

Consider any acute angle $\angle abc$ and any angle $\angle def$.

\ind Choose points $a^*,d^*$ such that $\B(a,b,a^*)$ and $\B(d,e,d^*)$.

\ind Then $\angle abc \smaller \angle{a^*}bc$,

\ind so $\angle abc \smaller \angle def \OR \angle def \smaller
\angle{d^*}ef \OR \angle{d^*}ef \smaller \angle{a^*}bc$.

\ind But theorem~4.31(i) gives $\angle{d^*}ef \smaller \angle{a^*}bc \imp
\angle def \bigger \angle abc$.

\ind So we have $\angle abc \smaller \angle def \OR \angle def \smaller
\angle{d^*}ef$,

\ind i.e., $\angle abc \smaller \angle def \OR \angle def \acute$.

This shows that $\forall\angle abc,\angle def\ (\angle abc \acute \imp \angle
abc \smaller \angle def \OR \angle def \acute)$.

\medbreak

(vii) is proved like (vi), with the direction of $\smaller$ reversed.

\medbreak

(viii)

Consider any angles $\angle abc,\angle def$ such that $\angle abc \smaller
\angle def$.

\ind Choose points $a^*,d^*$ such that $\B(a,b,a^*)$ and $\B(d,e,d^*)$.

\ind Then $\angle abc \smaller \angle{a^*}bc \OR \angle{a^*}bc \smaller
\angle{d^*}ef \OR \angle{d^*}ef \smaller \angle def$.

\ind But $\angle{a^*}bc \smaller \angle{d^*}ef$ would imply by theorem~4.31(i)
$\angle abc \bigger \angle def$, contrary to hypothesis,

\ind so in fact $\angle abc \smaller \angle{a^*}bc \OR \angle{d^*}ef \smaller
\angle def$,

\ind i.e., $\angle abc \acute \OR \angle def \obtuse$.

This shows that $\forall\angle abc,\angle def\ (\angle abc \smaller \angle def
\imp \angle abc \acute \OR \angle def \obtuse)$.

\medbreak

(ix) follows immediately from (vi).

\medbreak

(x) follows immediately from (vii).

\medbreak

(xi) follows from (v), (ix) and (x).

\medbreak

(xii)

Consider any points $a,b$ such that $a \apart b$.

\ind By axiom~4.2 choose a point $a^*$ such that $\B(a,b,a^*)$ and $\seg ba
\cong \seg b{a^*}$.

\ind Since $a \apart a^*$, theorem~4.4(iv) gives $\seg aa \shorter \seg
a{a^*}$,

\ind so, by theorem~4.25(i) (side-angle-side), $\angle aba \smaller \angle
ab{a^*}$,

\ind so $\angle aba \acute$.

This shows that $\forall^\# a,b\ \angle aba \acute$.

\medbreak

(xiii)

Consider any points $a,b,a^*$ such that $\B(a,b,a^*)$.

\ind By part~(xii) $\angle aba \acute$,

\ind so $\angle aba \smaller \angle ab{a^*}$,

\ind so $\angle ab{a^*} \obtuse$.

This shows that $\forall a,b,a^*\ (\B(a,b,a^*) \imp \angle ab{a^*} \obtuse)$.

\medbreak

(xiv)

Consider any points $a,b,a^*,c$ such that $\B(a,b,a^*)$ and $b \apart c$.

\ind Then $\angle abc \acute \iff \angle abc \smaller \angle{a^*}bc \iff
\angle{a^*}bc \bigger \angle abc \iff \angle{a^*}bc \obtuse$.

This shows that $\forall a,b,a^*,c\ (\B(a,b,a^*) \and b \apart c \imp (\angle
abc \acute \iff \angle{a^*}bc \obtuse))$.

\medbreak

(xv)

Consider any right angle $\angle abc$.

\ind Choose a point $a^*$ such that $\B(a,b,a^*)$.

\ind By parts~(xii,xiii) $\angle aba$ is acute and $\angle ab{a^*}$ is obtuse,

\ind so by parts~(i,ii) $\angle aba \smaller \angle abc \smaller \angle
ab{a^*}$,

\ind so by theorem~4.21(viii) $c \out ab$,

\ind i.e., $a,b,c$ are contralinear.

This shows that $\forall\angle abc\ (\angle abc \isright \imp a,b,c \cl)$. \qed
}

\subhead{4.4. Midpoints, perpendiculars, mediators and orthogonal projections}

\defn A point $c$ is a \i{midpoint} of the points $a$ and $b$ iff $c \in \seg
ab$ and $\seg ac \cong \seg bc$.

\theorem 4.38.

\item{(i)} $\forall^\# a,b\ \forall c\ (\seg ac \cong \seg bc \imp (c \in ab
\iff c \in \seg ab \iff \B(a,c,b)))$

\item{(ii)} $\forall^\# a,b\ \exists! c\ c \midp ab$

\item{(iii)} $\forall l\ \forall a,b\from l\ \exists!c\ c \midp ab$

\indentedlayout{

\proof

(i)

Consider any separate points $a,b$ and any point $c$ such that $\seg ac \cong
\seg bc$.

\ind Theorem~2.40(ix) gives $\B(a,c,b) \imp c \in \seg ab$.

\ind Theorem~2.40(x) gives $c \in \seg ab \imp c \in ab$.

\ind Suppose $c \in ab$.

\iind Since $a \apart b$, we have $a \apart c \OR c \apart b$.

\iind However, since $\seg ac \cong \seg bc$, theorem~4.4(v) gives $a \apart
c \iff b \apart c$.

\iind So $a,b \apart c$,

\iind so by axiom~2.6 $\B(c,a,b) \OR \B(a,c,b) \OR \B(a,b,c)$.

\iind Theorem~4.3(ii) gives $\B(c,a,b) \imp \seg ac \shorter \seg bc$
and $\B(a,b,c) \imp \seg bc \shorter \seg ac$,

\iind so in fact the only possible case is $\B(a,c,b)$.

\ind This shows that $c \in ab \imp \B(a,c,b)$.

\ind Thus $c \in ab \iff c \in \seg ab \iff \B(a,c,b)$.

This shows that $\forall^\# a,b\ \forall c\ (\seg ac \cong \seg bc \imp (c \in
ab \iff c \in \seg ab \iff \B(a,c,b)))$.

\medbreak

(ii)

Consider any separate points $a,b$.

\ind By theorem~1.4(iii) choose a point $d \out ab$.

\ind By theorem~4.33(i) choose points $d^*,c$ such that $\B(a,c,b)$ and
$\B(d,c,d^*)$ and $\seg ad \cong \seg b{d^*}$ and $\seg bd \cong \seg a{d^*}$.

\ind Now $d \apart a,b$, so by theorem~4.4(v) $d^* \apart b,a$.

\ind Also $d \out ab=ac$, so $c \out ad$.

\ind Since $d \out ab=bc$ and $c \in bc$, theorem~1.14(i) gives $d^* \out bc$.

\ind Also, $\triangle bad \cong \triangle ab{d^*}$,

\ind so
$$\eqqalign\quad{
\angle cad &= \angle bad &\text{by theorem~2.62(v), since $\B(a,c,b)$}\cr
&\cong \angle ab{d^*} &\text{since $\triangle bad \cong \triangle ab{d^*}$}\cr
&= \angle cb{d^*} &\text{by theorem~2.62(v), since $\B(a,c,b)$.}\cr
}$$

\ind Also, $\triangle ad{d^*} \cong \triangle b{d^*}d$,

\ind so
$$\eqqalign\quad{
\angle adc &= \angle ad{d^*} &\text{by theorem~2.62(v), since
$\B(d,c,d^*)$}\cr
&\cong \angle b{d^*}d
&\text{since $\triangle ad{d^*} \cong \triangle b{d^*}d$}\cr
&= \angle b{d^*}c &\text{by theorem~2.62(v), since $\B(d,c,d^*)$.}\cr
}$$

\ind Hence, since $\seg ad \cong \seg b{d^*}$, theorem~4.34(iv)
(angle-side-angle) gives $\triangle acd \cong \triangle bc{d^*}$,

\ind so $\seg ac \cong \seg bc$,

\ind so since $c \in ab$ part~(i) gives $c \in \seg ab$,

\ind so $c \midp ab$.

\ind Thus $\exists c\ c \midp ab$.

\ind To show uniqueness consider any $c_1,c_2$ that are midpoints of $a$ and
$b$.

\iind Then $c_1,c_2 \in \seg ab$ and $\seg a{c_1}\cong \seg b{c_1}$
and $\seg a{c_2} \cong \seg b{c_2}$.

\iind By part~(i), $\B(a,c_1,b)$ and $\B(a,c_2,b)$.

\iind Suppose $c_1 \apart c_2$.

\iiind Then $\apart\!(a,c_1,c_2)$ and $a,c_1,c_2 \in ab$,

\iiind so by axiom~2.6 $\B(c_1,a,c_2) \OR \B(a,c_1,c_2) \OR \B(a,c_2,c_1)$.

\iiind Suppose $\B(c_1,a,c_2)$.

\iiiind Then since $\B(a,c_2,b)$ we have $\B_4(c_1,a,c_2,b)$, so $\B(c_1,a,b)$,

\iiiind contrary to the fact that $\B(a,c_1,b)$.

\iiind This rules out $\B(c_1,a,c_2)$.

\iiind Suppose $\B(a,c_1,c_2)$.

\iiiind Then since $\B(a,c_2,b)$ we have $\B_4(a,c_1,c_2,b)$, so
$\B(c_1,c_2,b)$,

\iiiind Then by theorem~4.3(ii) $\seg b{c_2} \shorter \seg b{c_1} = \seg
a{c_1} \shorter \seg a{c_2} = \seg b{c_2}$,

\iiiind which is a contradiction.

\iiind This rules out $\B(a,c_1,c_2)$.

\iiind Similarly, swapping $c_1 \leftrightarrow c_2$, we rule out
$\B(a,c_2,c_1)$.

\iiind Hence all three cases are impossible, giving a contradiction.

\iind This shows that $c_1 = c_2$.

\ind This shows that $\exists^{\le1} c\ c \midp ab$.

\ind Thus $\exists! c\ c \midp ab$.

This shows that $\forall^\# a,b\ \exists! c\ c \midp ab$.

\medbreak

(iii)

Consider any line $l$ and any points $a,b\from l$.

\ind By theorem~2.7(i) choose a point $d \from l$ such that $d \apart a,b$.

\ind By axiom~4.2 choose a point $e$ such that $\B(d,b,e)$ and $\seg ad \cong
\seg be$.

\ind Then $e \in db = l$ and $d \apart e$.

\ind Since $\B(d,b,e)$, theorem~2.1(iii) gives $b \apart a \OR \B(d,a,e)$.

\ind By part~(ii), $b \apart a \imp \exists c\ c\text{ is a midpoint of } a
\text{ and } b$.

\ind Suppose $\B(d,a,e)$.

\iind By part~(ii) choose $c$ as the midpoint of $d$ and $e$: i.e., $c \in
\seg de$ and $\seg cd \cong \seg ce$.

\iind By part~(i) $\B(d,c,e)$.

\iind Then $a \sim_d c$ and $b \sim_e c$,

\iind so, since $\seg ad \cong \seg be$ and $\seg cd \cong \seg ce$,
theorem~4.5(ii) gives $\seg ac \cong \seg bc$.

\iind Suppose $c \out \seg ab$.

\iiind Then by theorem~2.40(iv) $c \apart a,b$,

\iiind so $a \sim_{cl} b \OR a \simapart_{cl} b$.

\iiind Suppose $a \sim_{cl} b$.

\iiiind Then $a \sim_c b$,

\iiiind so by theorem~4.3(iv) $a=b$,

\iiiind so $\seg ad \cong \seg be \cong \seg ae$,

\iiiind so since $a \in l = de$ part~(i) says that $a$ is a midpoint of
$d$ and $e$,

\iiiind so by part~(ii) $a=c$,

\iiiind which contradicts $a \sim_c b$.

\iiind This rules out $a \sim_c b$.

\iiind Suppose $a \simapart_{cl} b$.

\iiiind This means that $\B(a,c,b)$,

\iiiind so by theorem~2.40(ix) $c \in \seg ab$,

\iiiind contrary to hypothesis.

\iiind This rules out $a \simapart_{cl} b$.

\iiind Thus both cases are impossible, giving a contradiction.

\iind This shows that $c \in \seg ab$,

\iind so $c$ is a midpoint of $a$ and $b$.

\iind Thus $\exists c\ c \text{ is a midpoint } a \text{ and } b$.

\ind This shows that $\B(d,a,e) \imp \exists c\ c \text{ is a midpoint } a
\text{ and } b$.

\ind Thus in both cases $\exists c\ c \text{ is a midpoint } a \text{ and }
b$.

\ind To prove uniqueness consider any points $c_1,c_2$ that are midpoints of $a$
and $b$.

\iind Suppose $c_1 \apart c_2$.

\iiind By theorem~2.40(xii) $a \apart b$,

\iiind so by part~(ii) $c_1 = c_2$,

\iiind contrary to hypothesis.

\iind This shows that $c_1 = c_2$.
\ind This shows that $\exists^{\le1} c\ c \midp ab$.

\ind Thus $\exists!c\ c \midp ab$.

This shows that $\forall l\ \forall a,b\from l\ \exists!c\ c \midp ab$. \qed }

\conjecture $\forall a,b\ \exists!c\ c$ is a midpoint of $a$ and $b$.

\medskip\f
(This will be proved in the Euclidean case in \S5.5: see theorem~5.31(ii).)

\theorem 4.39. $\forall a,b,c,d\ (\B(a,c,b) \and \seg ac \cong \seg bc \imp
(\B(a,d,b) \iff d \in ab \and \seg cd \shorter \seg ca))$

\indentedlayout{

\proof

Consider any points $a,b,c,d$ such that $\B(a,c,b)$ and $\seg ac \cong \seg bc$.

\ind Suppose $\B(a,d,b)$.

\iind Then $c,d \in ab$.

\iind Since $\apart\!(a,d,b)$ axiom~4.3 gives $\seg cd \incong \seg ca$,

\iind so $\seg cd \shorter \seg ca \OR \seg ca \shorter \seg cd$.

\iind Suppose $\seg ca \shorter \seg cd$.

\iiind By theorem~4.4(i) $c \apart d$,

\iiind so since $\B(a,c,b)$ theorem~2.1(v) gives $\B(a,c,d) \OR \B(d,c,b)$.

\iiind Suppose $\B(a,c,d)$.

\iiiind Since $\B(a,d,b)$ we have $\B_4(a,c,d,b)$, so $\B(c,d,b)$,

\iiiind so by theorem~4.3(ii) $\seg cd \shorter \seg cb$,

\iiiind which contradicts $\seg cb \cong \seg ca \shorter \seg cd$.

\iiind This rules out $\B(a,c,d)$.

\iiind Suppose $\B(d,c,b)$.

\iiiind Since $\B(a,d,b)$ we have $\B_4(a,d,c,b)$, so $\B(a,d,c)$,

\iiiind so by theorem~4.3(ii) $\seg dc \shorter \seg ac$,

\iiiind which contradicts $\seg ca \shorter \seg cd$.

\iiind This rules out $\B(d,c,b)$.

\iiind Thus both cases are impossible, giving a contradiction.

\iind This rules out $\seg ca \shorter \seg cd$.

\iind Hence the only possible case is $\seg cd \shorter \seg ca$.

\ind This shows that $\B(a,d,b) \imp d \in ab \and \seg cd \shorter \seg ca$.

\ind Conversely, suppose $d \in ab$ and $\seg cd \shorter \seg ca$.

\iind Axiom~4.4 says $\seg ca \longer \seg cd \imp c \out \seg ba \OR \seg ba
\longer \seg bd \OR \seg bc \shorter \seg bc$,

\iind but $c \in \seg ba$, so in fact $\seg ba \longer \seg bd$.

\iind Axiom~4.4 also says $\seg cb \longer \seg cd \imp c \out \seg ab \OR \seg
ab \longer \seg ad \OR \seg ac \shorter \seg ac$,

\iind but $\seg cb \cong \seg ca \longer \seg cd$ and $c \in \seg ab$, so in
fact $\seg ab \longer \seg ad$. \iind Hence by theorem~4.2(ii)
$\apart\!(a,b,d)$,

\iind so by axiom~2.6 $\B(d,a,b) \OR \B(a,d,b) \OR \B(a,b,d)$.

\iind But by theorem~4.3(ii) $\B(d,a,b) \imp \seg ab \shorter \seg db$,
and $\B(a,b,d) \imp \seg ab \shorter \seg ad$,

\iind and we have already shown $\seg ba \longer \seg bd$ and $\seg ab \longer
\seg ad$,

\iind so in fact $\B(a,d,b)$.

\ind This shows that $d \in ab \and \seg cd \shorter \seg ca \imp \B(a,d,b)$.

This shows that $\forall a,b,c,d\ (\B(a,c,b) \and \seg ac \cong \seg bc \imp
(\B(a,d,b) \iff d \in ab \and \seg cd \shorter \seg ca))$. \qed }

\defn Lines $l$ and $m$ are \i{perpendicular at} a point $b$,
$$\eqalignno{
l \perp_b m
&\text{\quad iff\quad} b \in l,m \and \exists a\from l\ \exists
c\from m\ (b \apart a,c \and \angle abc \isright) &\text{(a)}\cr
&\text{\quad iff\quad} b \in l,m \and \forall a\from l\ \forall
c\from m\ (b \apart a,c \imp \angle abc \isright). &\text{(b)}
}$$
Lines $l$ and $m$ are \i{perpendicular}, $l \perp m$, iff $\exists b\ l \perp_b
m$.

\theorem 4.40. The two conditions for lines to be perpendicular at a point are
equivalent.

\indentedlayout{

\proof

Consider any lines $l,m$ and any point $b$.

\ind Suppose $b \in l,m \and \exists a\from l\ \exists
c\from m\ (b \apart a,c \and \angle abc \isright)$, i.e., condition~(a).

\iind Choose such points $a,c$.

\iind Consider any points $a'\from l$ and $c'\from m$ such that $b \apart
a',c'$.

\iiind Then $a \sim_{bl} a' \OR a \simapart_{bl} a'$,

\iiind and $c \sim_{bl} c' \OR c \simapart_{bl} c'$.

\iiind By theorem~2.62(v) $a \sim_{bl} a' \imp a \sim_b a' \imp \angle abc =
\angle{a'}bc$

\iiind and $c \sim_{bl} c' \imp c \sim_b c' \imp \angle{a'}bc =
\angle{a'}b{c'}$.

\iiind Since $\angle abc$ is right, $a \simapart_{bl} a' \imp \B(a,b,a') \imp
\angle abc \cong \angle{a'}bc$,

\iiind and $c \simapart_{bl} c' \imp \B(c,b,c') \imp \angle{a'}bc \cong
\angle{a'}b{c'}$.

\iiind So in all cases $\angle abc \cong \angle{a'}bc \cong \angle{a'}b{c'}$,

\iiind so by theorem~4.37(iii) $\angle{a'}b{c'}$ is right.

\iind This shows that $\forall a'\from l\ \forall c'\from m\ (b \apart a',c'
\imp \angle{a'}b{c'} \isright)$, i.e., condition~(b).

\ind This shows that condition~(a) $\imp$ condition~(b).

\ind Condition~(b) immediately implies condition~(a).

This shows that the two conditions are equivalent for all lines. \qed }

\theorem 4.41.

\item{(i)} $\forall l,m\ (l \perp m \imp l \apart m)$

\item{(ii)} $\forall l,m\ \forall b\ (l \perp_b m \imp l \meets_b m)$

\item{(iii)} $\forall l,m\ (l \perp m \imp \exists!b\ l \perp_b m)$

\item{(iv)} $\forall l,m\ \forall b\ (l \perp_b m \imp m \perp_b l)$

\item{(v)} $\forall P\ \forall l,m_1,m_2\liesin P\ \forall b_1,b_2\
(l \perp_{b_1} m_1 \and l \perp_{b_2} m_2 \imp (b_1 \apart b_2 \iff m_1 \apart
m_2))$

\item{(vi)} $\forall P\ \forall l,m_1,m_2\liesin P\ \forall a\ (l \perp
m_1,m_2 \and a \in m_1,m_2 \imp m_1 = m_2)$

\indentedlayout{

\proof

(i)

Consider any lines $l,m$ such that $l \perp m$.

\ind Choose a point $b$ such that $l \perp_b m$.

\ind Then $b \in l,m$;

\ind choose points $a \from l$ and $c\from m$ such that $b \apart a,c$ and
$\angle abc$ is right.

\ind By theorem~4.37(xv) $a,b,c$ are contralinear.

\ind Since $a \in l$ but $a \out bc=m$, this gives $l \apart m$.

This shows that $\forall l,m\ (l \perp m \imp l \apart m)$.

\medbreak

(ii)

Consider any lines $l,m$ and any point $b$ such that $l \perp_b m$.

\ind By part~(i), $l \apart m$,

\ind and $b \in l,m$,

\ind so $l \meets_b m$.

This shows that $\forall l,m\ \forall b\ (l \perp_b m \imp l \meets_b m)$.

\medbreak

(iii)

Consider any lines $l,m$ such that $l \perp m$.

\ind By definition, $\exists b\ l \perp_b m$.

\ind Consider any points $b_1,b_2$ such that $l \perp_{b_1} m$ and $l
\perp_{b_2} m$.

\iind By part~(ii) $l \meets_{b_1} m$ and $l \meets_{b_2} m$,

\iind so $b_1 \in l,m$,

\iind so $b_1 = b_2$.

\ind This shows that $\exists^{\le1} b\ l \perp_b m$.

\ind Thus $\exists!b\ l \perp_b m$.

This shows that $\forall l,m\ (l \perp m \imp \exists!b\ l \perp_b m)$.

\medbreak

(iv) is immediate from the definition.

\medbreak

(v)

Consider any plane $P$, any lines $l,m_1,m_2\liesin P$, and any points $b_1,b_2$
such that $l \perp_{b_1} m_1$ and $l \perp_{b_2} m_2$.

\ind Then $b_1 \in l,m_1$ and $b_2 \in l,m_2$.

\ind Suppose $b_1 \apart b_2$.

\iind By part~(i), $l \apart m_2$,

\iind so $b_1;b_2 \out l;m_2$,

\iind so in fact $b_1 \out m_2$,

\iind so $m_1 \apart m_2$.

\ind This shows that $b_1 \apart b_2 \imp m_1 \apart m_2$.

\ind Conversely, suppose $m_1 \apart m_2$.

\iind Choose a point $c_1\from m_1$ such that $b_1 \apart c_1$.

\iind Choose a point $e \from m_2$ such that $b_2 \apart e$.

\iind By axiom~4.2 choose a point $c_2$ such that $\B(e,b_2,c_2)$ and
$\seg{b_1}{c_1} \cong \seg{b_2}{c_2}$,

\iind and choose a point $c_2^*$ such that $\B(c_2,b_2,c_2^*)$ and
$\seg{b_1}{c_1} \cong \seg{b_2}{c_2^*}$.

\iind Then $c_2 \in eb_2 = m_2$ and $c_2^* \in b_2c_2 = m_2$.

\iind Since $b_1,c_1 \in m_1$, axiom~1.2 gives $b_1;c_1 \out m_2$,

\iind so, since $b_2,c_2,c_2^* \in m_2$, this gives $b_1 \apart b_2 \OR c_1
\apart c_2,c_2^*$.

\iind Suppose $c_1 \apart c_2,c_2^*$.

\iiind By theorem~2.7(i) choose a point $a\from l$ such that $a \apart b_1,b_2$.

\iiind Then $\angle a{b_2}{c_2}$ is right,

\iiind so $\angle a{b_2}{c_2} \cong \angle a{b_2}{c_2^*}$,

\iiind so, by theorem~4.25(ii) (side-angle-side),
$\triangle a{b_2}{c_2} \cong \triangle a{b_2}{c_2^*}$, i.e., $\seg a{c_2} \cong
\seg a{c_2^*}$.

\iiind Since $\apart\!(c_1,c_2,c_2^*)$, axiom~4.6 gives
$\seg a{c_1} \incong \seg a{c_2};\seg a{c_2^*} \OR \seg{b_2}{c_1} \incong
\seg{b_2}{c_2};\seg{b_2}{c_2^*} \OR {a,c_2,c_2^*,c_1 \text{
contraplanar}} \OR b_2,c_2,c_2^*,c_1 \text{ contraplanar}$.

\iiind But $a,b_2 \in l \liesin P$ and $c_2,c_2^* \in m_2 \liesin P$ and $c_1
\in m_1 \liesin P$,

\iiind so in fact $\seg a{c_1} \incong \seg a{c_2} \OR \seg{b_2}{c_1} \incong
\seg{b_2}{c_2}$.

\iiind Suppose $\seg a{c_1} \incong \seg a{c_2}$.

\iiiind By theorem~4.25(i) (side-angle-side), $\seg{b_1}a \incong \seg{b_2}a \OR
\seg{b_1}{c_1} \incong \seg{b_2}{c_2} \OR \angle a{b_1}{c_1} \incong \angle
a{b_2}{c_2}$,

\iiiind and since $\angle a{b_1}{c_1}$ and $\angle a{b_2}{c_2}$ are right this
simplifies to $\seg{b_1}a \incong \seg{b_2}a$,

\iiiind which implies $b_1 \apart b_2$.

\iiind This shows that $\seg a{c_1} \incong \seg a{c_2} \imp b_1 \apart
b_2$.

\iiind Suppose $\seg{b_2}{c_1} \incong \seg{b_2}{c_2}$.

\iiiind Thus $\seg{b_1}{c_1} \cong \seg{b_2}{c_2} \incong \seg{b_2}{c_1}$,

\iiiind so $b_1 \apart b_2$.

\iiind This shows that $\seg{b_2}{c_1} \incong \seg{b_2}{c_2} \imp b_1 \apart
b_2$.

\iiind Thus in both cases $b_1 \apart b_2$.

\iind This shows that $c_1 \apart c_2,c_2^* \imp b_1 \apart b_2$.

\iind Thus in both cases $b_1 \apart b_2$.

\ind This shows that $m_1 \apart m_2 \imp b_1 \apart b_2$.

\ind Thus $b_1 \apart b_2 \iff m_1 \apart m_2$.

This shows that $\forall P\ \forall l,m_1,m_2\liesin P\ \forall b_1,b_2\ (l
\perp_{b_1} m_1 \and l \perp_{b_2} m_2 \imp (b_1 \apart b_2 \iff m_1 \apart
m_2))$.

\medbreak

(vi)

Consider any plane $P$, any lines $l,m_1,m_2\liesin P$ such that $l \perp
m_1,m_2$, and any point $a \from m_1,m_2$.

\ind Choose a point $b_1$ such that $l \perp_{b_1} m_1$, and a point $b_2$ such
that $l \perp_{b_2} m_2$.

\ind Then by part~(ii) $l \meets_{b_1} m_1$ and $l \meets_{b_2} m_2$.

\ind Suppose $b_1 \apart b_2$.

\iind Then $b_1 \apart a \OR a \apart b_2$.

\iind Since $l \meets_{b_1} m_1$ and $a \in m_1$, this gives $b_1 \apart a \imp
a \out l$.

\iind Since $l \meets_{b_2} m_2$ and $a \in m_2$, this gives $a \apart b_2 \imp
a \out l$.

\iind Hence in either case $a \out l$,

\iind so $a \apart b_1,b_2$.

\iind Choose a point $c$ such that $\B(c,b_1,b_2)$.

\iind Note that $c \in b_1b_2 = l$ and $a \out l = cb_1$,

\iind so by theorem~4.33(ii) $\angle c{b_2}a \smaller \angle c{b_1}a$,

\iind but both $\angle c{b_2}a$ and $\angle c{b_1}a$ are right, so this
contradicts theorem~4.37(iii).

\ind This shows that $b_1 = b_2$,

\ind so by part~(v) $m_1 = m_2$.

This shows that $\forall P\ \forall l,m_1,m_2\liesin P\ \forall a\ (l \perp
m_1,m_2 \and a \in m_1,m_2 \imp m_1 = m_2)$. \qed }

\theorem 4.42. (Dropping a perpendicular to a line) $\forall l\ \forall a\out l\
\exists!b\ ab \perp_b l$

\medskip\f
(See theorem~4.142 below for a weak counterexample to $\forall l\ \forall a\
\exists m\ (a \in m \and m \perp l)$.)

\indentedlayout{

\proof

Consider any line $l$ and any point $a\out l$.

\ind Choose points $c,d \from l$ such that $c \apart d$.

\ind Then $a,c,d$ are contralinear.

\ind By axiom~4.5 choose points $b,a^*$ such that $b \in cd$ and $\B(a,b,a^*)$
and $\seg ca \cong \seg c{a^*}$ and $\seg da \cong \seg d{a^*}$.

\ind Then $b \in l$ and $c,d \apart a^*$ and $\triangle acd \cong
\triangle{a^*}cd$.

\ind Since $c \apart d$ theorem~2.23(ix) gives $b \sim_c d \OR b \sim_d c$.

\ind Suppose $b \sim_c d$.

\iind Then $b,d \apart c$ and
$$\eqqalign\ {
\angle acb &= \angle acd &\text{by theorem~2.62(iv), since $b \sim_c d$}\cr
&\cong \angle{a^*}cd
&\text{by theorem~4.24(ii) (side-side-side), since $\triangle acd \cong
\triangle{a^*}cd$}\cr
&= \angle{a^*}cb &\text{by theorem~2.62(iv), since $b \sim_c d$,}\cr
}$$

\iind so by theorem~4.25(ii) (side-angle-side) $\triangle acb \cong
\triangle{a^*}cb$,

\iind so $\angle abc \cong \angle{a^*}bc$,

\iind so $\angle abc$ is right,

\iind so $ab \perp_b l$.

\ind This shows that $b \sim_c d \imp ab \perp_b l$.

\ind Similarly, swapping $c \leftrightarrow d$, we have $b \sim_d c \imp ab
\perp_b l$.

\ind Hence in both cases $ab \perp_b l$.

\ind Thus $\exists b\ ab \perp_b l$.

\ind To prove uniqueness consider any points $b_1,b_2$ such that $ab_1
\perp_{b_1} l$ and $ab_2\perp_{b_2} l$.

\iind Suppose $b_1 \apart b_2$.

\iiind Choose a point $e$ such that $\B(e,b_1,b_2)$.

\iiind Then $e \in b_1b_2 = l$,

\iiind and by theorem~4.33(ii) $\angle e{b_2}a \smaller \angle e{b_1}a$,

\iiind contrary to theorem~4.37(v), since $\angle e{b_2}a$ and $\angle e{b_1}a$
are right.

\iind This shows that $b_1 = b_2$.

\ind This shows that $\exists^{\le1}b\ ab \perp_b l$.

\ind Thus $\exists!b\ ab \perp_b l$.

This shows that $\forall l\ \forall a\out l\ \exists!b\ ab \perp_b l$. \qed }

\theorem 4.43. $\forall b,a,b^*\ \forall l\ (\B(b,a,b^*) \and \seg ab \cong \seg
a{b^*} \and ab \perp_a l \imp \forall c\from l\ \seg bc \cong \seg{b^*}c)$

\indentedlayout{

\proof

Consider any points $b,a,b^*$ and any line $l$ such that $\B(b,a,b^*)$ and $\seg
ab \cong \seg a{b^*}$ and $ab \perp_a l$.

\ind Choose a point $d\from l$ such that $a \apart d$.

\ind Then $\angle bad$ is right, i.e., $\angle bad \cong \angle{b^*}ad$,

\ind so by theorem~4.25(ii) (side-angle-side) $\seg bd \cong \seg{b^*}d$.

\ind Consider any point $c\from l$.

\iind An instance of theorem~4.10(iii) is

\iind $\seg ca \cong \seg ca \and \seg ad \cong
\seg ad \and \seg cd \cong \seg cd \and \seg ab \cong
\seg a{b^*} \and \seg db \cong \seg d{b^*} \imp \seg cb \cong \seg c{b^*}$,

\iind so $\seg bc \cong \seg {b^*}c$.

\ind This shows that $\forall c\from l\ \seg bc \cong \seg{b^*}c$.

This shows that $\forall b,a,b^*\ \forall l\ (\B(b,a,b^*) \and \seg ab \cong
\seg a{b^*} \and ab \perp_a l \imp \forall c\from l\ \seg bc \cong \seg{b^*}c)$.
\qed }

\theorem 4.44. (Raising a perpendicular from a line, in a plane)

\item{(i)} $\forall P\ \forall l\liesin P\
\forall a\from l\ \exists!m\liesin P\ l \perp_a m$

\item{(ii)} $\forall P\ \forall l,l',m,m'\liesin P\ \forall a\ (l \perp_a m \and
l' \perp_a m' \and m \apart m' \imp l \apart l')$

\indentedlayout{

\proof

(i)

Consider any plane $P$, any line $l\liesin P$, and any point $a\from l$.

\ind By theorem~1.4(i) choose a point $b_1\from l$ such that $a \apart b_1$.

\ind By axiom~4.2 choose a point $b_2$ such that $\B(b_1,a,b_2)$ and $\seg
a{b_1} \cong \seg a{b_2}$.

\ind Then $b_1 \in l \liesin P$ and $b_2 \in ab_1 = l \liesin P$.

\ind By theorem~1.4(ii) choose a point $c_1 \from P$ such that $c_1 \out l$.

\ind By theorem~4.15(iv) choose the point $c_2$ such that $c_1 \sim_{lP} c_2$
and $\seg{b_1}{c_1} \cong \seg{b_2}{c_2}$ and $\seg{b_2}{c_1} \cong
\seg{b_1}{c_2}$.

\ind Then $c_2 \in P$ and $c_2 \out l$.

\ind Since $b_1 \in l$ but $c_1 \out l$ we have $b_1 \apart c_1$,

\ind so choose a point $d_1$ such that $\B(b_1,d_1,c_1)$.

\ind Then $d_1 \in b_1c_1 \liesin P$,

\ind and, since $b_1 \in l$ but $c_1 \out l$, theorem~1.14(i) gives $d_1 \out
l$.

\ind By theorem~4.15(iv) choose the point $d_2$ such that $d_1 \sim_{lP} d_2$
and $\seg{b_1}{d_1} \cong \seg{b_2}{d_2}$ and $\seg{b_2}{d_1} \cong
\seg{b_1}{d_2}$.

\ind Then $d_2 \in P$ and $d_2 \out l$.

\ind Since $c_1 \out l = ab_1$ and $\B(b_1,d_1,c_1)$, theorem~4.26 gives
$\angle{b_1}a{d_1} \smaller \angle{b_1}a{c_1}$.~(1)

\ind Hence $\angle{b_1}a{d_1} \smaller \angle{b_2}a{d_1} \OR \angle{b_2}a{d_1}
\smaller \angle{b_1}a{c_1}$.

\ind Suppose $\angle{b_1}a{d_1} \smaller \angle{b_2}a{d_1}$.

\iind By theorem~4.25(i) (side-angle-side) $\seg{b_1}{d_1} \shorter
\seg{b_2}{d_1} \cong \seg{b_1}{d_2}$,

\iind so $d_1 \apart d_2$.

\ind This shows that $\angle{b_1}a{d_1} \smaller \angle{b_2}a{d_1} \imp d_1
\apart d_2$.

\ind Suppose $\angle{b_2}a{d_1} \smaller \angle{b_1}a{c_1}$.

\iind Applying theorem~4.31(i) (supplementary angles) to (1), $\angle{b_2}a{c_1}
\smaller \angle{b_2}a{d_1} \smaller \angle{b_1}a{c_1}$,

\iind so by theorem~4.25(i) (side-angle-side) $\seg{b_2}{c_1} \smaller
\seg{b_1}{c_1} \cong \seg{b_2}{c_2}$,

\iind so $c_1 \apart c_2$.

\ind This shows that $\angle{b_2}a{d_1} \smaller \angle{b_1}a{c_1} \imp c_1
\apart c_2$.

\ind Combining the two cases, $d_1 \apart d_2 \OR c_1 \apart c_2$.

\ind So choose points $e_1,e_2$ as $d_1,d_2$ or $c_1,c_2$ such that $e_1
\apart e_2$.

\ind Then $e_1,e_2 \in P$ and $e_1,e_2 \out l$ and $e_1 \sim_{lP} e_2$ and
$\seg{b_1}{e_1} \cong \seg{b_2}{e_2}$ and $\seg{b_2}{e_1} \cong \seg{b_1}{e_2}$,

\ind so $\triangle{b_1}{e_1}{e_2} \cong \angle{b_2}{e_2}{e_1}$.

\ind By theorem~4.38(ii) choose $f$ as the midpoint of $e_1$ and $e_2$.

\ind Then $\seg{e_1}f \cong \seg{e_2}f$, and, by theorem~4.38(i),
$\B(e_1,f,e_2)$.

\ind Since $e_1 \sim_{lP} e_2$, we have $f \out l$,

\ind so $f \apart a$.

\ind Also, $f \in e_1e_2 \liesin P$ and $af \liesin P$.

\ind Thus
$$\hskip-7pt\eqqalign\ {
\angle{b_1}{e_1}f &= \angle{b_1}{e_1}{e_2}
&\text{by theorem~2.62(v), since $\B(e_1,f,e_2)$}\cr
&\cong \angle{b_2}{e_2}{e_1}
&\text{by theorem~4.24(ii) (side-side-side), since $\triangle{b_1}{e_1}{e_2}
\cong \angle{b_2}{e_2}{e_1}$}\cr
&=\angle{b_2}{e_2}f
&\text{by theorem~2.62(v), since $\B(e_1,f,e_2)$}\cr
}$$

\ind so by theorem~4.25(ii) (side-angle-side) $\triangle{b_1}{e_1}f \cong
\triangle{b_2}{e_2}f$, i.e., $\seg{b_1}f \cong \seg{b_2}f$,

\ind so $\triangle{b_1}af \cong \triangle{b_2}af$,

\ind so by theorem~4.24(ii) (side-side-side) $\angle{b_1}af \cong
\angle{b_2}af$,

\ind so $\angle{b_1}af$ is right,

\ind so $l \perp_a af$.

\ind Thus, taking $m$ as $af$, we have $\exists m \liesin P\ l \perp_a m$.~(5)

\ind Consider any lines $m_1,m_2 \liesin P$ such that $l \perp_a m_1,m_2$.

\iind Then $a \in m_1,m_2$ and $l \perp m_1,m_2$,

\iind so by theorem~4.41(vi) $m_1=m_2$.

\ind This shows that $\exists^{\le1} m \liesin P\ l \perp_a m$.~(6)

\ind By (5) and (6), $\exists!m\liesin P\ l \perp_a m$.

This shows that $\forall P\ \forall l\liesin P\ \forall a\from l\ \exists!m
\liesin P\ l \perp_a m$.

\medbreak

(ii)

Consider any plane $P$, any lines $l,l',m,m'\liesin P$, and any point $a$, such
that $l \perp_a m$ and $l' \perp_a m'$ and $m \apart m'$.

\ind Choose a point $b \from l$ such that $a \apart b$.

\ind By axiom~4.2 choose a point $b^*$ such that $\B(b,a,b^*)$ and $\seg ab
\cong \seg a{b^*}$.

\ind Choose a point $c_0 \from l'$ such that $a \apart c_0$.

\ind By axiom~4.2 choose a point $c$ such that $\B(c_0,a,c)$ and $\seg ab
\cong \seg ac$,

\ind and choose a point $c^*$ such that $\B(c,a,c^*)$ and $\seg ab \cong \seg
a{c^*}$.

\ind Then $b^* \in l$ and $c,c^* \in l' \liesin P$.

\ind Choose a point $d \from m$ such that $a \apart d$.

\ind By theorem~4.43 $\seg bd \cong \seg {b^*}d$.

\ind Since $m \apart m'$, $m \meets_a m'$, so $d \out m'$,

\ind and since $l' \perp_a m'$ theorem~4.41(ii) gives $l' \meets_a m'$, so
$c,c^* \out m'$,

\ind so $c \simapart_{m'P} c^*$,

\ind so $c \simapart_{m'P} d \OR c^* \simapart_{m'P} d$.

\ind Suppose $c \simapart_{m'P} d$.

\iind Choose $e \from m'$ such that $\B(c,e,d)$.

\iind By theorem~4.43 $\seg ce \cong \seg{c^*}e$.

\iind Since $c \apart c^*$ theorem~4.4(iv) gives $\seg cc \shorter \seg{c^*}c$.

\iind Hence by axiom~4.7 $\seg cd \longer \seg{c^*}d$.

\ind This shows that $c \simapart_{m'P} d \imp \seg cd \longer \seg{c^*}d$.

\ind Similarly $c^* \simapart_{m'P} d \imp \seg{c^*}d \longer \seg cd$.

\ind Hence in either case $\seg cd \incong \seg{c^*}d$.

\ind Hence $\seg cd \incong \seg bd,\seg{b^*}d \OR \seg bd,\seg{b^*}d
\incong \seg{c^*}d$,

\ind so by theorem~4.2(ii) $c \apart b,b^* \OR b,b^* \apart c^*$,

\ind so, since $\seg ac \cong \seg a{c^*} \cong \seg ab \cong \seg a{b^*}$,
axiom~4.3 gives $c \out bb^* \OR c^* \out bb^*$,

\ind so $l \apart l'$.

This shows that $\forall P\ \forall l,l',m,m'\liesin P\ \forall a\ (l \perp_a m
\and l' \perp_a m' \and m \apart m' \imp l \apart l')$. \qed }

\theorem 4.45. (Raising a perpendicular from a line)
$\forall l\ \forall a\from l\ \exists m\ l \perp_a m$

\indentedlayout{

\proof

Consider any line $l$ and any point $a \from l$.

\ind By theorem~1.4(iii) choose a point $b$ such that $b \out l$.

\ind By theorem~1.11(i) choose the plane $P$ such that $b \in P$ and $l \liesin
P$.

\ind By theorem~4.44(i) choose the line $m \liesin P$ such that $l \perp_a m$.

\ind Thus $\exists m\ l \perp_a m$.

This shows that $\forall l\ \forall a\from l\ \exists m\ l \perp_a m$. \qed }

\defn For any separate points $a,b$, a plane $P$ is a \i{mediator} of $a$ and
$b$ iff $\forall c\from P\ \seg ac \cong \seg bc$.

\theorem 4.46. For any points $a,b$,

\item{(i)} $\forall^\# c_1,c_2\ (\seg a{c_1} \cong \seg b{c_1} \and \seg a{c_2}
\cong \seg b{c_2} \imp \forall c\from c_1c_2\ \seg ac \cong \seg bc)$

\item{(ii)} $\forall^\text{cl} c_1,c_2,c_3\ (\seg a{c_1} \cong \seg b{c_1} \and
\seg a{c_2} \cong \seg b{c_2} \and \seg a{c_3} \cong \seg b{c_3} \imp \forall
c\from c_1c_2c_3\ \seg ac \cong \seg bc)$

\item{(iii)} $\forall^\text{cp} c_1,c_2,c_3,c_4\ (\seg a{c_1} \cong \seg b{c_1}
\and \seg a{c_2} \cong \seg b{c_2} \and \seg a{c_3} \cong \seg b{c_3} \and \seg
a{c_4} \cong \seg b{c_4} \imp \forall c\ \seg ac \cong \seg bc)$

\item{(iv)} $\forall^\# c_1,c_2\ (\seg a{c_1} \cong \seg b{c_1} \and \seg
a{c_2} \cong \seg b{c_2} \imp \forall c\ (\seg ac \incong \seg bc \imp c \out
c_1c_2))$

\item{(v)} $\forall^\text{cl} c_1,c_2,c_3\ (\seg a{c_1} \cong \seg b{c_1}
\and \seg a{c_2} \cong \seg b{c_2} \and \seg a{c_3} \cong \seg b{c_3} \imp
\forall c\ (\seg ac \incong \seg bc \imp c \out c_1c_2c_3))$

\item{(vi)} $a \apart b \imp \forall^\text{cl} c_1,c_2,c_3\ (\seg a{c_1} \cong
\seg b{c_1} \and \seg a{c_2} \cong \seg b{c_2} \and \seg a{c_3} \cong \seg
b{c_3} \imp \forall c\ (\seg ac \cong \seg bc \imp c \in c_1c_2c_3))$.

\indentedlayout{

\proof Consider any points $a,b$.

(i)

Consider any separate points $c_1,c_2$ such that $\seg a{c_1} \cong \seg b{c_1}$
and $\seg a{c_2} \cong \seg b{c_2}$.

\ind Consider any point $c\from c_1c_2$.

\iind An instance of theorem~4.10(iii) is

\iind $\seg c{c_1} \cong \seg c{c_1} \and \seg{c_1}{c_2} \cong
\seg{c_1}{c_2} \and \seg c{c_2} \cong \seg c{c_2} \and \seg{c_1}a \cong
\seg{c_1}b \and \seg{c_2}a \cong \seg{c_2}b \imp \seg ca \cong \seg cb$,

\iind so $\seg ac \cong \seg bc$.

\ind This shows that $\forall c\from c_1c_2\ \seg ac \cong \seg bc$.

This shows that $\forall^\# c_1,c_2\ (\seg a{c_1} \cong \seg b{c_1} \and \seg
a{c_2} \cong \seg b{c_2} \imp \forall c\from c_1c_2\ \seg ac \cong \seg bc)$.

\medbreak

(ii)

Consider any contralinear points $c_1,c_2,c_3$ such that $\seg a{c_1} \cong \seg
b{c_1}$ and $\seg a{c_2} \cong \seg b{c_2}$ and $\seg a{c_3} \cong \seg b{c_3}$.

\ind Consider any point $c\from c_1c_2c_3$.

\iind By theorem~1.5(viii) $c_1,c_2,c$ or $c_1,c_3,c$ or $c_2,c_3,c$ are
contralinear.

\iind Suppose $c_1,c_2,c$ are contralinear.

\iiind Choose a point $c_3^*$ such that $\B(c_3,c_1,c_3^*)$.

\iiind Then $c_3^* \in c_1c_3 \liesin c_1c_2c_3$,

\iiind and by part~(i) $\seg a{c_3^*} \cong \seg b{c_3^*}$.

\iiind We have $c_3 \out c_1c_2$,

\iiind so by theorem~2.17(viii) $c_3 \simapart_{c_1c_2,c_1c_2c_3} c_3^*$,

\iiind so since $c \out c_1c_2$ this gives $c \simapart_{c_1c_2,c_1c_2c_3} c_3
\OR c \simapart_{c_1c_2,c_1c_2c_3}c_3^*$.

\iiind Suppose $c \simapart_{c_1c_2,c_1c_2c_3} c_3$.

\iiiind Choose a point $d\from c_1c_2$ such that $\B(c,d,c_3)$.

\iiiind Then by part~(i) $\seg ad \cong \seg bd$ and hence $\seg ac \cong \seg
bc$.

\iiind This shows that $c \simapart_{c_1c_2,c_1c_2c_3} c_3 \imp
\seg ac \cong \seg bc$.

\iiind Similarly $c \simapart_{c_1c_2,c_1c_2c_3}c_3^* \imp \seg ac \cong \seg
bc$.

\iiind Thus in both cases $\seg ac \cong \seg bc$.

\iind This shows that $c_1,c_2,c \cl \imp \seg ac \cong \seg bc$.

\iind Similarly, $c_1,c_3,c \cl \imp \seg ac \cong \seg bc$,

\iind and $c_2,c_3,c \cl \imp \seg ac \cong \seg bc$.

\iind Hence in all three cases $\seg ac \cong \seg bc$.

\ind This shows that $\forall c\from c_1c_2c_3\ \seg ac \cong \seg bc$.

This shows that $\forall^\text{cl} c_1,c_2,c_3\ (\seg a{c_1} \cong \seg b{c_1}
\and \seg a{c_2} \cong \seg b{c_2} \and \seg a{c_3} \cong \seg b{c_3} \imp
\forall c\from c_1c_2c_3\ \seg ac \cong \seg bc)$.

\medbreak

(iii)

Consider any contraplanar points $c_1,c_2,c_3,c_4$ such that $\seg a{c_1} \cong
\seg b{c_1}$ and $\seg a{c_2} \cong \seg b{c_2}$ and $\seg a{c_3} \cong \seg
b{c_3}$ and $\seg a{c_4} \cong \seg b{c_4}$.

\ind Consider any point $c$.

\iind By theorem~1.15(viii) $c_1,c_2,c_3,c$ or $c_1,c_2,c_4,c$ or
$c_1,c_3,c_4,c$ or $c_2,c_3,c_4,c$ are contraplanar.

\iind Suppose $c_1,c_2,c_3,c$ are contraplanar.

\iiind Choose a point $c_4^*$ such that $\B(c_4,c_1,c_4^*)$.

\iiind Then $c_4^* \in c_1c_4$,

\iiind so by part~(i) $\seg a{c_4^*} \cong \seg b{c_4^*}$.

\iiind We have $c_4 \out c_1c_2c_3$ and $c_1 \in c_1c_2c_3$, so by
theorem~1.14(v) $c_4^* \out c_1c_2c_3$,

\iiind so $c_4 \simapart_{c_1c_2c_3} c_4^*$,

\iiind so, since $c \out c_1c_2c_3$, we have $c \simapart_{c_1c_2c_3} c_4
\OR c \simapart_{c_1c_2c_3} c_4^*$.

\iiind Suppose $c \simapart_{c_1c_2c_3} c_4$.

\iiiind Choose a point $d\from c_1c_2c_3$ such that $\B(c,d,c_4)$.

\iiiind Then by part~(ii) $\seg ad \cong \seg bd$ and hence by
part~(i) $\seg ac \cong \seg bc$.

\iiind This shows that $c \simapart_{c_1c_2c_3} c_4 \imp \seg ac \cong \seg bc$.

\iiind Similarly $c \simapart_{c_1c_2c_3} c_4^* \imp \seg ac \cong \seg bc$.

\iiind Thus in both cases $\seg ac \cong \seg bc$.

\iind This shows that $c_1,c_2,c_3,c \cp \imp \seg ac \cong \seg bc$.

\iind Similarly, $c_1,c_2,c_4,c \cp \imp \seg ac \cong \seg bc$,

\iind and $c_1,c_3,c_4,c \cp \imp \seg ac \cong \seg bc$,

\iind and $c_2,c_3,c_4,c \cp \imp \seg ac \cong \seg bc$.

\iind Hence in all four cases $\seg ac \cong \seg bc$.

\ind This shows that $\forall c\ \seg ac \cong \seg bc$.

This shows that $\forall^\text{cp} c_1,c_2,c_3,c_4\ (\seg a{c_1} \cong \seg
b{c_1} \and \seg a{c_2} \cong \seg b{c_2} \and \seg a{c_3} \cong \seg b{c_3}
\and \seg a{c_4} \cong \seg b{c_4} \imp \forall c\ \seg ac \cong \seg bc)$.

\medbreak

(iv)

Consider any separate points $c_1,c_2$ such that $\seg a{c_1} \cong \seg b{c_1}$
and $\seg a{c_2} \cong \seg b{c_2}$.

\ind Consider any point $c$ such that $\seg ac \incong \seg bc$.

\iind Consider any point $d \in c_1c_2$.

\iiind By part~(i) $\seg ad \cong \seg bd$,

\iiind so $\seg ac \incong \seg ad \OR \seg bd \incong \seg bc$,

\iiind so in either case $c \apart d$.

\iind This shows that $\forall d\from c_1c_2\ c \apart d$,

\iind so, by the closest-point hypothesis (lwCPH), $c \out c_1c_2$.

\ind This shows that $\forall c\ (\seg ac \incong \seg bc \imp c \out c_1c_2)$.

This shows that $\forall^\# c_1,c_2\ (\seg a{c_1} \cong \seg b{c_1} \and \seg
a{c_2} \cong \seg b{c_2} \imp \forall c\ (\seg ac \incong \seg bc \imp c \out
c_1c_2))$.

\medbreak

(v)

Consider any contralinear points $c_1,c_2,c_3$ such that $\seg a{c_1} \cong \seg
b{c_1}$ and $\seg a{c_2} \cong \seg b{c_2}$ and $\seg a{c_3} \cong \seg b{c_3}$.

\ind Consider any point $c$ such that $\seg ac \incong \seg bc$.

\iind Consider any point $d \in c_1c_2c_3$.

\iiind By part~(ii) $\seg ad \cong \seg bd$,

\iiind so $\seg ac \incong \seg ad \OR \seg bd \incong \seg bc$,

\iiind so in either case $c \apart d$.

\iind This shows that $\forall d\from c_1c_2c_3\ c \apart d$,

\iind so, by the closest-point hypothesis (pwCPH), $c \out c_1c_2c_3$.

\ind This shows that $\forall c\ (\seg ac \incong \seg bc \imp c \out
c_1c_2c_3)$.

This shows that $\forall^\text{cl} c_1,c_2,c_3\ (\seg a{c_1} \cong \seg b{c_1}
\and \seg a{c_2} \cong \seg b{c_2} \and \seg a{c_3} \cong \seg b{c_3} \imp
\forall c\ (\seg ac \incong \seg bc \imp c \out c_1c_2c_3))$.

\medbreak

(vi)

Suppose $a \apart b$ and consider any contralinear points $c_1,c_2,c_3$ such
that $\seg a{c_1} \cong \seg b{c_1}$ and $\seg a{c_2} \cong \seg b{c_2}$ and
$\seg a{c_3} \cong \seg b{c_3}$.

\ind Consider any point $c$ such that $\seg ac \cong \seg bc$.

\iind Suppose $c \out c_1c_2c_3$.

\iiind Then $c_1,c_2,c_3,c$ are contraplanar,

\iiind so by part~(iii) $\forall d\ \seg ad \cong \seg bd$.

\iiind But theorem~4.4(iv) (positive line segments) gives $\seg aa \shorter
\seg ba$,

\iiind so this is a contradiction.

\iind This shows that $c \in c_1c_2c_3$.

\ind This shows that $\forall c\ (\seg ac \cong \seg bc \imp c \in c_1c_2c_3)$.

This shows that $a \apart b \imp \forall^\text{cl} c_1,c_2,c_3\ (\seg a{c_1}
\cong \seg b{c_1} \and \seg a{c_2} \cong \seg b{c_2} \and \seg a{c_3} \cong \seg
b{c_3} \imp \forall c\ (\seg ac \cong \seg bc \imp c \in c_1c_2c_3))$. \qed }

\theorem 4.47. For any separate points $a,b$,

\smallskip

\item{(i)} there is a unique mediator plane $P$ of $a$ and $b$

\smallskip\f
and for this mediator plane $P$

\smallskip

\item{(ii)} $a \simapart_P b$

\item{(iii)} $\forall c\ (a \sim_P c \iff \seg ac \shorter \seg bc)$

\item{(iv)} $\forall c\ (b \sim_P c \iff \seg ac \longer \seg bc)$

\item{(v)} $\forall c\ (c \out P \iff \seg ac \incong \seg bc)$

\item{(vi)} $\forall c\ (c \in P \iff \seg ac \cong \seg bc)$.

\indentedlayout{

\proof

Consider any separate points $a,b$.

\ind (i)

\ind By theorem~4.38(v) choose the midpoint $d$ of $a$ and $b$.

\ind Then $\seg ad \cong \seg bd$, and, by theorem~4.38(i), $\B(a,d,b)$.

\ind By theorem~1.4(iii) choose a point $e_1 \out ab$,

\ind and choose a plane $Q \equiv abe_1$.

\ind By theorem~4.44(i) choose the line $m \liesin Q$ such that $ab \perp_d m$.

\ind By theorem~1.4(i) choose a point $e\from m$ such that $d \apart e$.

\ind Then $d,e \in m \liesin Q$.

\ind By theorem~4.41(i,ii) $ab \apart m$ and $ab \meets_d m$,

\ind so $e \out ab = ad = bd$,

\ind so $Q=abe=ade=bde$.

\ind By theorem~1.4(vi) choose a point $f_1 \out Q$.

\ind Now, $ab \liesin Q$, so $f_1 \out ab$,

\ind so choose a plane $R \equiv abf_1$.

\ind By theorem~4.44(i) choose the line $n \liesin R$ such that $ab \perp_d n$.

\ind By theorem~1.4(i) choose a point $f\from n$ such that $d \apart f$.

\ind Then $d,f \in n \liesin R$.

\ind By theorem~4.41(i,ii) $ab \apart n$ and $ab \meets_d n$,

\ind so $f \out ab$.

\ind Now, since $f_1 \in R$ but $f_1 \out Q$, we have $Q \apart R$,

\ind so $Q \meets_{ab} R$,

\ind so $f \out Q \contains m = de$,

\ind so choose a plane $P \equiv def$.

\ind Since $ab \perp_d m$ and $e \in m$ and $e \apart d$, $\angle ade$ is right,

\ind so $\angle ade \cong \angle bde$,

\ind so by theorem~4.25(v) (side-angle-side) $\seg ae \cong \seg be$.

\ind Similarly, since $ab \perp_d n$ and $f \in n$ and $f \apart d$, $\angle
adf$ is right,

\ind so $\angle adf \cong \angle bdf$,

\ind so by theorem~4.25(v) (side-angle-side) $\seg af \cong \seg bf$.

\ind Applying theorem~4.46(ii) to $d,e,f$ gives $\forall c\from P\ \seg ac \cong
\seg bc$.

\ind Thus $P$ is a mediator of $a$ and $b$.

\ind To prove uniqueness consider any mediator planes $P_1,P_2$ of $a$ and $b$.

\iind Choose contralinear points $c_1,c_2,c_3 \from P_1$; i.e., $P_1 =
c_1c_2c_3$.

\iind Then $\seg a{c_1} \cong \seg b{c_1}$ and $\seg a{c_2} \cong \seg b{c_2}$
and $\seg a{c_3} \cong \seg b{c_3}$,

\iind so by theorem~4.46(vi) $\forall c\ (c \in P_2 \imp \seg ac \cong \seg bc
\imp c \in P_1)$,

\iind so $P_1=P_2$.

\ind This shows that there is at most one mediator of $a$ and $b$.

\ind Thus there is a unique mediator of $a$ and $b$. This proves part~(i).

\medbreak

\ind Now choose $P$ as the mediator of $a$ and $b$.

\smallbreak

\ind Choose contralinear points $c_1,c_2,c_3 \from P$; i.e., $P = c_1c_2c_3$.

\ind Then $\seg a{c_1} \cong \seg b{c_1}$ and $\seg a{c_2} \cong \seg b{c_2}$
and $\seg a{c_3} \cong \seg b{c_3}$,

\ind so by theorem~4.46(v) $\forall c\ (\seg ac \incong \seg bc \imp c \out
P)$,~(1)

\ind and by theorem~4.46(vi) $\forall c\ (\seg ac \cong \seg bc \imp c \in
P)$.~(2)

\medbreak

\ind (ii)

\ind By theorem~4.38(v) choose the midpoint $d$ of $a$ and $b$.

\ind Then $\seg ad \cong \seg bd$, and, by theorem~4.38(i), $\B(a,d,b)$,

\ind so, by (2), $d \in P$.

\ind Theorem~4.4(vii) gives $\seg aa \shorter \seg ba$ and $\seg ab \longer \seg
bb$,

\ind so, by (1), $a,b \out P$.

\ind Thus $a \simapart_P b$.

\medbreak

\ind (iii,iv)

\ind Consider any point $c$ such that $a \sim_P c$.

\iind Then by part~(ii) $b \simapart_P c$,

\iind so choose a point $e\from P$ such that $\B(b,e,c)$.

\iind We have $\seg ab \longer \seg bb$ and $\seg ae \cong \seg be$,

\iind so by axiom~4.7 $\seg ac \shorter \seg bc$.

\ind This shows that $\forall c\ (a \sim_P c \imp \seg ac \shorter \seg
bc)$.~(3)

\ind Similarly, swapping $a$ and $b$, we show $\forall c\ (b \sim_P c \imp \seg
ac \longer \seg bc)$.~(4)

\ind Consider any point $c$ such that $\seg ac \shorter \seg bc$.

\iind Hence $\seg ac \incong \seg bc$,

\iind so by (1) $c \out P$,

\iind so by part~(ii) $a \sim_P c \OR b \sim_P c$.

\iind But (4) gives $b \sim_P c \imp \seg ac \longer \seg bc$,

\iind so in fact $a \sim_P c$.

\ind This shows that $\forall c\ (\seg ac \shorter \seg bc \imp a \sim_P c)$,

\ind which together with (3) gives part~(iii): $\forall c\ (a \sim_P c \iff \seg
ac \shorter \seg bc)$.

\ind Similarly we show $\forall c\ (\seg ac \longer \seg bc \imp b \sim_P c)$,

\ind which together with (4) gives part~(iv): $\forall c\ (b \sim_P c \iff \seg
ac \longer \seg bc)$.

\medbreak

\ind (v)

\ind We have $\forall c\ (c \out P \iff a \sim_P c \OR b \sim_P c \iff \seg ac
\shorter \seg bc \OR \seg ac \longer \seg bc \iff \seg ac \incong \seg bc)$.

\medbreak

\ind (vi)

\ind This follows by contraposing part~(v).

This proves the theorem. \qed }

\theorem 4.48.

\item{(i)} $\forall l,m\ \forall a\ (l \perp_a m \imp \forall b\
\forall c \from m\ (\seg bc \shorter \seg ac \imp b \out l))$

\item{(ii)} $\forall l,m\ \forall a\ (l \perp_a m \imp \forall b\from l\ \forall
c\from m\ \seg ac \shortereq \seg bc)$

\item{(iii)} $\forall l,m\ \forall a\ (l \perp_a m \imp \forall b\from l\
\forall c\from m\ (\seg ac \shorter \seg bc \iff a \apart b))$

\item{(iv)} $\forall l,m,l',m'\ \forall a,a'\ (l \perp_a m \and l'
\perp_{a'} m' \imp \forall b\from l\ \forall c\from m\ \forall b'\from l'\
\forall c'\from m'\ (\seg ab \cong \seg{a'}{b'} \imp (\s ac \iff \s bc)))$

\item{(v)} $\forall l,m,l',m'\ \forall a,a'\ (l \perp_a m \and l'
\perp_{a'} m' \imp \forall b\from l\ \forall c\from m\ \forall b'\from l'\
\forall c'\from m'\ (\s ab \imp \s bc \OR \l ac))$

\item{(vi)} $\forall l,m,l',m'\ \forall a,a'\ (l \perp_a m \and l'
\perp_{a'} m' \imp \forall b\from l\ \forall c\from m\ \forall b'\from l'\
\forall c'\from m'\ (\s bc \imp \s ab \OR \s ac))$

\indentedlayout{

\proof

(i)

Consider any lines $l,m$ and any point $a$ such that $l \perp_a m$.

\ind Consider any point $b$ and any point $c\from m$ such that $\seg bc
\shorter \seg ac$.

\iind By theorem~4.2(ii) $b \apart a$,

\iind and by theorem~4.4(i) $a \apart c$.

\iind By axiom~4.2 choose a point $c^*$ such that $\B(c,a,c^*)$ and $\seg ac
\cong \seg a{c^*}$.

\iind Thus $c^* \in ca = m$.

\iind Axiom~4.7 gives $\seg bc \shorter \seg ac \imp \seg ba \shorter \seg aa
\OR \seg b{c^*} \longer \seg a{c^*}$,

\iind but theorem~4.4(ii) gives $\seg aa \shortereq \seg ba$,

\iind so in fact $\seg b{c^*} \longer \seg a{c^*} \cong \seg ac \longer \seg
bc$.

\iind Construct the mediator plane $P$ of $c$ and $c^*$.

\iind Consider any point $d \from l$.

\iiind By theorem~4.43 $\seg cd \cong \seg{c^*}d$,

\iiind so $d \in P$.

\iind This shows that $\forall d\from l\ d \in P$, i.e., $l \liesin P$.
\iind By theorem~4.47(v) $b \out P$,

\iind so $b \out l$.

\ind This shows that $\forall b\ \forall c \from m\ (\seg bc \shorter \seg ac
\imp b \out l)$.

This shows that $\forall l,m\ \forall a\ (l \perp_a m \imp \forall b\ \forall c
\from m\ (\seg bc \shorter \seg ac \imp b \out l))$.

\medbreak

(ii) follows from part~(i) by contraposition.

\medbreak

(iii)

Consider any lines $l,m$ and any point $a$ such that $l \perp_a m$, and any
points $b\from l$ and $c\from m$.

\ind It is immediate that $\seg ac \shorter \seg bc \imp a \apart b$.

\ind Suppose $a \apart b$.

\iind By theorem~4.4(iv) $\seg aa \shorter \seg ba$,

\iind so $a \apart c \OR \seg ac \shorter \seg bc$.

\iind Suppose $a \apart c$.

\iiind By axiom~4.2 choose a point $c^*$ such that $\B(c,a,c^*)$ and $\seg ac
\cong \seg a{c^*}$.

\iiind By theorem~4.10(i) $\seg aa \shorter \seg ba \imp \seg ac \shorter \seg
bc \OR \seg a{c^*} \shorter \seg b{c^*}$.

\iiind Since $l \perp_a m$, $\angle bac$ is right,

\iiind so $\angle bac \cong \angle ba{c^*}$,

\iiind so, by theorem~4.25(ii) (side-angle-side), $\triangle bac \cong
\triangle ba{c^*}$, i.e., $\seg bc \cong \seg b{c^*}$,

\iiind so $\seg ac \shorter \seg bc \iff \seg a{c^*} \shorter \seg b{c^*}$.

\iiind Thus $\seg ac \shorter \seg bc$.

\iind This shows that $a \apart c \imp \seg ac \shorter \seg bc$.

\iind Thus in both cases $\seg ac \shorter \seg bc$.

\ind This shows that $a \apart b \imp \seg ac \shorter \seg bc$.

\ind Thus $\seg ac \shorter \seg bc \iff a \apart b$.

This shows that $\forall l,m\ \forall a\ (l \perp_a m \imp \forall b\from l\
\forall c\from m\ (\seg ac \shorter \seg bc \iff a \apart b))$.

\medbreak

(iv)

Consider any lines $l,m,l',m'$ and any points $a,a'$ such that $l \perp_a m$ and
$l' \perp_{a'} m'$, and any points $b\from l$, $c\from m$, $b'\from l'$,
$c'\from m'$ such that $\seg ab \cong \seg{a'}{b'}$.

\ind By theorem~4.2(iii,iv) $\s ac \imp a \apart b \OR a' \apart b' \OR \s
bc$,~(1)

\ind and $\s bc \imp a \apart b \OR a' \apart b' \OR \s ac$.~(2)
\ind By theorem~4.4(v) (positive line segments) $a \apart b \iff a' \apart
b'$.~(3)

\ind Suppose $a \apart b$ and $a' \apart b'$.

\iind By axiom~4.2 choose a point $d$ such that $\B(b,a,d)$ and $\seg ba
\cong \seg da$,

\iind and also choose a point $d'$ such that $\B(b',a',d')$ and
$\seg{b'}{a'} \cong \seg{d'}{a'}$.

\iind Suppose $\seg bc \incong \seg dc$.

\iiind Then $\seg bc \incong \seg ba \OR \seg{d}a \cong \seg ba \incong \seg
dc$,

\iiind so by theorem~4.2(ii) $c \apart a$ in both cases,

\iiind so $\angle bac$ is right,

\iiind so $\angle bac \cong \angle dac$,

\iiind so by theorem~4.25(ii) (side-angle-side) $\triangle bac \cong
\triangle dac$,

\iiind so $\seg bc \cong \seg dc$,

\iiind contrary to hypothesis.

\iind This shows that $\seg bc \cong \seg dc$.

\iind Similarly $\seg{b'}{c'} \cong \seg{d'}{c'}$.

\iind Suppose $\s ac$.

\iiind Then by theorem~4.10(i) $\s bc \OR \s dc$,

\iiind so in both cases $\s bc$.

\iind This shows that $\s ac \imp \s bc$.

\iind Conversely suppose $\s bc$.

\iiind Then by axiom~4.7 $\s ac \OR \l dc$,

\iiind but $\l dc$ implies $\l bc$, contrary to hypothesis,

\iiind so in fact $\s ac$.

\iind This shows that $\s bc \imp \s ac$.

\ind This shows that $a \apart b \and a' \apart b' \imp (\s ac \iff \s
bc)$.~(4)

\ind By (1--4), $\s ac \iff \s bc$.

This shows that $\forall l,m,l',m'\ \forall a,a'\ (l \perp_a m \and l'
\perp_{a'} m' \imp \forall b\from l\ \forall c\from m\ \forall b'\from l'\
\forall c'\from m'\ (\seg ab \cong \seg{a'}{b'} \imp (\s ac \iff \s bc)))$.

\medbreak

(v)

Consider any lines $l,m,l',m'$ and any points $a,a'$ such that $l \perp_a m$ and
$l' \perp_{a'} m'$, and any points $b\from l$, $c \from m$, $b'\from l'$,
$c'\from m'$ such that $\s ab$.

\ind Then by theorem~4.4(i) (positive line segments) $a' \apart b'$,

\ind but $l' \meets_{a'} m'$, so $b' \out m'$, so $b' \apart c'$,

\ind so by theorem~4.4(v) $b \apart c \OR \s bc$.

\ind Suppose $b \apart c$.

\iind Then $b \apart a \OR a \apart c$.

\iind Suppose $b \apart a$.

\iiind By theorem~4.3(iv) choose the point $b^*$ such that $b \sim_a b^*$ and
$\seg a{b^*} \cong \seg{a'}{b'}$.

\iiind Since $\seg ab \shorter \seg{a'}{b'} \cong \seg a{b^*}$, part~(iv)
gives $\seg bc \shorter \seg{b^*}c$,

\iiind so $\seg bc \shorter \seg{b'}{c'} \OR \seg{b'}{c'} \shorter \seg{b^*}c$.

\iiind If $\seg{b'}{c'} \shorter \seg{b^*}c$ then since $\seg{a'}{b'} \cong
\seg a{b^*}$ part~(iv) gives $\seg{a'}{c'} \shorter \seg ac$.

\iiind Thus $\s bc \OR \l ac$.

\iind This shows that $b \apart a \imp \s bc \OR \l ac$.

\iind Suppose $a \apart c$.

\iiind By theorem~4.4(v) $a' \apart c' \OR \seg{a'}{c'} \shorter \seg ac$.

\iiind Suppose $a' \apart c'$.

\iiiind By theorem~4.3(vi) choose the point $c^*$ such that $c \sim_a c^*$ and
$\seg a{c^*} \cong \seg{a'}{c'}$.

\iiiind Then since $\s ab$ part~(iv) gives $\seg b{c^*} \shorter \seg{b'}{c'}$,

\iiiind so $\seg b{c^*} \shorter \seg bc \OR \seg bc \shorter \seg{b'}{c'}$.

\iiiind If $\seg b{c^*} \shorter \seg bc$ then by part~(iv) $\seg{a'}{c'} \cong
\seg a{c^*} \shorter \seg ac$.

\iiiind Thus $\s bc \OR \l ac$.

\iiind This shows that $a' \apart c' \imp \s bc \OR \l ac$.

\iiind Thus in both cases $\s bc \OR \l ac$.

\iind This shows that $a \apart c \imp \s bc \OR \l ac$.

\iind Thus in both cases $\s bc \OR \l ac$.

\ind This shows that $b \apart c \imp \s bc \OR \l ac$.

\ind Thus in both cases $\s bc \OR \l ac$.

This shows that $\forall l,m,l',m'\ \forall a,a'\ (l \perp_a m \and l'
\perp_{a'} m' \imp \forall b\from l\ \forall c\from m\ \forall b'\from l'\
\forall c'\from m'\ (\s ab \imp \s bc \OR \l ac))$.

\medbreak

(vi)

Consider any lines $l,m,l',m'$ and any points $a,a'$ such that $l \perp_a m$ and
$l' \perp_{a'} m'$, and any points $b\from l$, $c \from m$, $b'\from l'$,
$c'\from m'$ such that $\s bc$.

\ind By theorem~4.2(iii,iv) $b \apart a \OR b' \apart a' \OR \s ac$.~(1)

\ind Moreover theorem~4.4(v) (positive line segments) gives
$a' \apart b' \imp a \apart b \OR \s ab$.~(2)

\ind Suppose $a \apart b$.

\iind By part~(iii) $\seg ac \shorter \seg bc$,

\iind so $\seg ac \shorter \seg{a'}{c'} \OR \seg{a'}{c'} \shorter \seg bc$.

\iind Suppose $\seg{a'}{c'} \shorter \seg bc$.

\iiind Then $\seg{a'}{c'} \shorter \seg bc \shorter \seg{b'}{c'}$,

\iiind so by theorem~4.2(ii) $a' \apart b'$.

\iiind By theorem~4.3(iv) choose the point $b^*$ such that $b^* \sim_a b$ and
$\seg a{b^*} \cong \seg{a'}{b'}$.

\iiind Since $\s bc$ we have $\seg bc \shorter \seg{b^*}c \OR \seg{b^*}c
\shorter \seg{b'}{c'}$,

\iiind so by part~(iv) $\seg ab \shorter \seg a{b^*} \OR \seg ac \shorter
\seg{a'}{c'}$,

\iiind so $\s ab \OR \s ac$.

\iind This shows that $\seg{a'}{c'} \shorter \seg bc \imp \s ab \OR \s ac$.

\iind Thus in both cases $\s ab \OR \s ac$.

\ind This shows that $a \apart b \imp \s ab \OR \s ac$.~(3)

\ind By (1--3), $\s ab \OR \s ac$.

This shows that $\forall l,m,l',m'\ \forall a,a'\ (l \perp_a m \and l'
\perp_{a'} m' \imp \forall b\from l\ \forall c\from m\ \forall b'\from l'\
\forall c'\from m'\ (\s bc \imp \s ab \OR \s ac))$. \qed }

\defn A plane $P$ is \i{perpendicular to} a line $l$ \i{at} a point $a$, $P
\perp_a l$ or $l \perp_a P$, iff
$$ a \in P,l \and \forall b\from P\ \forall c\from l\ (a \apart b,c \imp
\angle bac \isright). $$
$P$ is \i{perpendicular to} $l$, $P \perp l$ or $l \perp P$, iff $\exists a\ P
\perp_a l$.

\theorem 4.49.

\item{(i)} $\forall P\ \forall l\ (P \perp l \imp l \liesout P)$

\item{(ii)} $\forall P\ \forall l\ \forall a\ (P \perp_a l \imp P \meets_a l)$

\item{(iii)} $\forall P\ \forall l\ (P \perp l \imp \exists!a\ P \perp_a l)$

\item{(iv)} $\forall P\ \forall l\ \forall a\from P\ (P \perp_a l \iff
\forall m\liesin P\ (a \in m \imp m \perp_a l))$

\item{(v)} $\forall P\ \forall l_1,l_2\ \forall a_1,a_2\ (P \perp_{a_1} l_1
\and P \perp_{a_2} l_2 \imp (a_1 \apart a_2 \iff l_1 \apart l_2))$

\item{(vi)} $\forall P_1,P_2\ \forall l\ \forall a_1,a_2\ (P_1 \perp_{a_1} l
\and P_2 \perp_{a_2} l \imp (a_1 \apart a_2 \iff P_1 \apart P_2))$

\item{(vii)} $\forall P\ \forall l_1,l_2\ \forall c\ (P \perp l_1,l_2 \and c \in
l_1,l_2 \imp l_1=l_2)$

\item{(viii)} $\forall P_1,P_2\ \forall l\ \forall b\ (P_1,P_2 \perp l \and b
\in P_1,P_2 \imp P_1=P_2)$

\indentedlayout{

\proof

(i)

Consider any plane $P$ and any line $l$ such that $P \perp l$.

\ind Choose a point $a$ such that $P \perp_a l$.

\ind Thus $a \in P,l$.

\ind By theorem~1.4(i) choose a point $c \in l$ such that $c \apart a$.

\ind Consider any point $b\from P$.

\iind Now $c \apart b \OR b \apart a$.

\iind Suppose $b \apart a$.

\iiind Then $\angle bac$ is right,

\iiind whereas by theorem~4.37(xii) $\angle cac$ is acute,

\iiind so by theorem~4.37(i) $\angle cac \smaller \angle bac$,

\iiind so by theorem~4.19(ii) $c \apart b$.

\iind This shows that $b \apart a \imp c \apart b$

\iind Hence in both cases $c \apart b$.

\ind This shows that $\forall b\from P\ c \apart b$,

\ind so by the closest-point hypothesis (pwCPH) $c \out P$,

\ind so $l \liesout P$.

This shows that $\forall P\ \forall l\ (P \perp l \imp l \liesout P)$.

\medbreak

(ii)

Consider any plane $P$, and line $l$, and any point $a$ such that $P \perp_a l$.

\ind By part~(i) $l \liesout P$,

\ind and $a \in P,l$,

\ind so $P \meets_a l$

This shows that $\forall P\ \forall l\ \forall a\ (P \perp_a l \imp P \meets_a
l)$.

\medbreak

(iii)

Consider any plane $P$ and any line $l$ such that $P \perp l$.

\ind By definition, $\exists a\ P \perp_a l$.

\ind Consider any points $a_1,a_2$ such that $P \perp_{a_1} l$ and $P
\perp_{a_2} l$.

\iind Then $a_1 \in P,l$ and by part~(ii) $P \meets_{a_2} l$,

\iind so $a_1 = a_2$.

\ind This shows that $\exists^{\le1}a\ P \perp_a l$.

\ind Thus $\exists!a\ P \perp_a l$.

This shows that $\forall P\ \forall l\ (P \perp l \imp \exists!a\ P \perp_a l)$.

\medbreak

(iv)

Consider any plane $P$, any line $l$, and any point $a\from P$.

\ind Suppose $P \perp_a l$.

\iind Then $a \in l$.

\iind Consider any line $m \liesin P$ such that $a \in m$.

\iiind Consider any points $b \from m$ and $c\from l$ such that $a \apart b,c$.

\iiiind Then $b \in P$,

\iiiind so, since $P \perp_a l$, this implies that $\angle bac$ is right.

\iiind This shows that $\forall b\from m\ \forall c\from l\ (a \apart b,c \imp
\angle bac \isright)$,

\iiind i.e., $m \perp_a l$.

\iind This shows that $\forall m \liesin P\ (a \in m \imp m \perp_a l)$.

\ind This shows that $P \perp_a l \imp \forall m \liesin P\ (a \in m \imp m
\perp_a l)$.

\ind Conversely suppose $\forall m\liesin P\ (a \in m \imp m \perp_a l)$.

\iind By theorem~1.10(vi) choose a line $m$ such that $a \in m$ and $m\liesin
P$.

\iind Then by hypothesis $m \perp_a l$,

\iind so $a \in l$.

\iind Consider any points $b\from P$ and $c\from l$ such that $a \apart b,c$.

\iiind Then $ab \liesin P$ and $a \in ab$,

\iiind so by hypothesis $ab \perp_a l$,

\iiind so $\angle bac$ is right.

\iind This shows that $\forall b\from P\ \forall c\from l\ (a \apart b,c \imp
\angle bac \isright)$,

\iind so $P \perp_a l$.

\ind This shows that $\forall m\liesin P\ (a \in m \imp m \perp_a l) \imp P
\perp_a l$,

This shows that $\forall P\ \forall l\ \forall a\from P\ (P \perp_a l \iff
\forall m\liesin P\ (a \in m \imp m \perp_a l))$.

\medbreak

(v)

Consider any plane $P$, any lines $l_1,l_2$, and any points $a_1,a_2$ such that
$P \perp_{a_1} l_1$ and $P \perp_{a_2} l_2$.

\ind Then $a_1 \in P,l_1$ and $a_2 \in P,l_2$.

\ind By parts~(i,ii) $l_1,l_2 \liesout P$ and $P \meets_{a_1} l_1$ and $P
\meets_{a_2} l_2$.

\ind Suppose $a_1 \apart a_2$.

\iind Then $P \meets_{a_2} l_2$ gives $a_1 \out l_2$,

\iind and since $a_1 \in l_1$ this gives $l_1 \apart l_2$.

\ind This shows that $a_1 \apart a_2 \imp l_1 \apart l_2$.

\ind Conversely suppose $l_1 \apart l_2$.

\iind Choose a point $c_2 \from l_2$ such that $c_2 \out l_1$.

\iind Then $c_2 \apart a_2 \OR a_2 \out l_1$.

\iind Note that $a_2 \out l_1 \imp a_2 \apart a_1$.

\iind Suppose $c_2 \apart a_2$.

\iiind Then since $P \meets_{a_2} l_2$ we have $c_2 \out P$.

\iiind By theorem~1.4(i) choose a point $e \from l_1$ such that $a_1 \apart e$.

\iiind By axiom~4.2 choose a point $c_1$ such that $\B(e,a_1,c_1)$ and
$\seg{a_1}{c_1} \cong \seg{a_2}{c_2}$,

\iiind and then choose a point $c_1^*$ such that $\B(c_1^*,a_1,c_1)$ and
$\seg{a_1}{c_1^*} \cong \seg{a_2}{c_2}$.

\iiind Then $c_1 \in ea_1 = l_1$ and $c_1^* \in a_1c_1 = l_1$,

\iiind and since $P \meets_{a_1} l_1$ this gives $c_1,c_1^* \out P$,

\iiind so $c_1 \simapart_P c_1^*$,

\iiind so $c_1 \sim_P c_2 \OR c_1^* \sim_P c_2$.

\iiind Suppose $c_1 \sim_P c_2$.

\iiiind Since $c_1 \in l_1$ and $c_2 \out l_1$, we have $c_1 \apart c_2$,

\iiiind so by theorem~4.47(i) choose $Q$ as the mediator plane of $c_1$ and
$c_2$.

\iiiind Then by theorem~4.47(ii) $c_1 \simapart_Q c_2$,

\iiiind so by theorem~2.15(iii) $P \apart Q$,

\iiiind so choose a point $b\from P$ such that $b \out Q$.

\iiiind Then by theorem~4.47(v) $\seg b{c_1} \incong \seg b{c_2}$,

\iiiind so since $\seg{a_1}{c_1} \cong \seg{a_2}{c_2}$ we have $\seg b{c_1}
\incong \seg{a_1}{c_1} \OR \seg{a_2}{c_2} \incong \seg b{c_2}$,

\iiiind so $b \apart a_1 \OR a_2 \apart b$.

\iiiind Suppose $b \apart a_1$.

\iiiiind Then $b \apart a_2 \OR a_2 \apart a_1$.

\iiiiind Suppose $b \apart a_2$.

\iiiiiind Then $\angle b{a_1}{c_1}$ and $\angle b{a_2}{c_2}$ are both right,

\iiiiiind so by theorem~4.37(iii) $\angle b{a_1}{c_1} \cong \angle
b{a_2}{c_2}$,

\iiiiiind so by theorem~4.25(i) (side-angle-side) $\seg b{a_1} \incong \seg
b{a_2}$,

\iiiiiind so $a_1 \apart a_2$.

\iiiiind This shows that $b \apart a_2 \imp a_1 \apart a_2$.

\iiiiind Thus in both cases $a_1 \apart a_2$.

\iiiind This shows that $b \apart a_1 \imp a_1 \apart a_2$.

\iiiind Similarly, $a_2 \apart b \imp a_1 \apart a_2$.

\iiiind Thus in both cases $a_1 \apart a_2$.

\iiind This shows that $c_1 \sim_P c_2 \imp a_1 \apart a_2$.

\iiind Similarly, $c_1^* \sim_P c_2 \imp a_1 \apart a_2$.

\iiind Thus in both cases $a_1 \apart a_2$.

\iind This shows that $c_2 \apart a_2 \imp a_1 \apart a_2$.

\iind Thus in both cases $a_1 \apart a_2$.

\ind This shows that $l_1 \apart l_2 \imp a_1 \apart a_2$.

\ind Thus $a_1 \apart a_2 \iff l_1 \apart l_2$.

This shows that $\forall P\ \forall l_1,l_2\ \forall a_1,a_2\ (P \perp_{a_1} l_1
\and P \perp_{a_2} l_2 \imp (a_1 \apart a_2 \iff l_1 \apart l_2))$.

\medbreak

(vi)

Consider any planes $P_1,P_2$, any line $l$, and any points $a_1,a_2$ such that
$P_1 \perp_{a_1} l$ and $P_2 \perp_{a_2} l$.

\ind Then $a_1 \in P_1,l$ and $a_2 \in P_2,l$,

\ind and by parts~(i,ii) $l \liesout P_1,P_2$ and $P_1 \meets_{a_1} l$ and
$P_2 \meets_{a_2} l$.

\ind Suppose $a_1 \apart a_2$.

\iind Since $P_2 \meets_{a_2} l$ and $a_1 \in l$, this implies $a_1 \out P_2$,

\iind and since $a_1 \in P_1$ this gives $P_1 \apart P_2$.

\ind This shows that $a_1 \apart a_2 \imp P_1 \apart P_2$.

\ind Conversely suppose $P_1 \apart P_2$.

\iind Choose a point $b_1 \from P_1$ such that $b_1 \out P_2$.

\iind Then $b_1 \apart a_1 \OR a_1 \out P_2$.

\iind It is immediate that $a_1 \out P_2 \imp a_1 \apart a_2$.

\iind Suppose $b_1 \apart a_1$.

\iiind Since $P_1 \meets_{a_1} l$ and $b_1 \in P_1$, this gives $b_1 \out l$.

\iiind By theorem~1.11(i) choose the plane $Q$ such that $b_1 \in Q$ and $l
\liesin Q$.

\iiind Since $l \liesout P_1,P_2$ and $l \liesin Q$, theorem~1.13 gives $P_1,P_2
\apart Q$.

\iiind Also $a_1 \in P_1,Q$ and $a_2 \in P_2,Q$.

\iiind So choose lines $m_1,m_2$ such that $P_1 \meets_{m_1} Q$ and
$P_2 \meets_{m_2} Q$.

\iiind Then $m_1 \liesin P_1,Q$ and $m_2 \liesin P_2,Q$ and $a_1 \in m_1$ and
$a_2 \in m_2$,

\iiind so by part~(iv) $m_1 \perp_{a_1} l$ and $m_2 \perp_{a_2} l$.

\iiind Also, $b_1 \in m_1$ and $b_1 \out m_2$,

\iiind so $m_1 \apart m_2$,

\iiind so by theorem~4.41(v) $a_1 \apart a_2$.

\iind This shows that $b_1 \apart a_1 \imp a_1 \apart a_2$.

\iind Thus in both cases $a_1 \apart a_2$.

\ind This shows that $P_1 \apart P_2 \imp a_1 \apart a_2$.

This shows that $\forall P_1,P_2\ \forall l\ \forall a_1,a_2\ (P_1 \perp_{a_1} l
\and P_2 \perp_{a_2} l \imp (a_1 \apart a_2 \iff P_1 \apart P_2))$.

\medbreak

(vii)

Consider any plane $P$, any lines $l_1,l_2$ such that $P \perp l_1,l_2$, and any
point $c \from l_1,l_2$.

\ind Choose points $a_1,a_2$ such that $P \perp_{a_1} l_1$ and $P \perp_{a_2}
l_2$.

\ind Then $a_1 \in P,l_1$ and $a_2 \in P,l_2$,

\ind and by parts~(i,ii) $l_1,l_2 \liesout P$ and $P \meets_{a_1} l_1$ and
$P \meets_{a_2} l_2$.

\ind Suppose $a_1 \apart a_2$.

\iind Then $a_1 \apart c \OR c \apart a_2$.

\iind Since $P \meets_{a_1} l_1$ and $c \in l_1$, this gives $a_1 \apart c
\imp c \out P$.

\iind Since $P \meets_{a_2} l_2$ and $c \in l_2$, this gives $c \apart a_2
\imp c \out P$.

\iind Thus in both cases $c \out P$,

\iind so $c \apart a_1,a_2$ and $c \out P \contains a_1a_2$.

\iind Choose a point $b$ such that $\B(b,a_1,a_2)$.

\iind Then $b \in a_1a_2 \liesin P$ and $c \out a_1a_2 = ba_1$,

\iind so by theorem~4.33(ii) $\angle b{a_2}c \smaller \angle b{a_1}c$,

\iind but both $\angle b{a_2}c$ and $\angle b{a_1}c$ are right,
so this contradicts theorem~4.37(iii).

\ind This shows that $a_1 = a_2$,

\ind so by part~(v) $l_1 = l_2$.

This shows that $\forall P\ \forall l_1,l_2\ \forall c\ (P \perp l_1,l_2 \and c
\in l_1,l_2 \imp l_1=l_2)$.

\medbreak

(viii)

Consider any planes $P_1,P_2$, any line $l$, and any point $b$ such that
$P_1,P_2 \perp l$ and $b \in P_1,P_2$.

\ind Choose a point $a_1$ such that $P_1 \perp_{a_1} l$ and a point $a_2$ such
that $P_2 \perp_{a_2} l$.

\ind Then $a_1 \in P_1,l$ and $a_2 \in P_2,l$,

\ind and by parts~(i,ii) $l \liesout P_1,P_2$ and $P_1 \meets_{a_1} l$ and
$P_2 \meets_{a_2} l$.

\ind Suppose $a_1 \apart a_2$.

\iind Then $a_1 \apart b \OR b \apart a_2$.

\iind Now, $P_1 \meets_{a_1} l$ gives $a_1 \apart b \imp b \out l$,

\iind and $P_2 \meets_{a_2} l$ gives $b \apart a_2 \imp b \out l$.

\iind Thus in both cases $b \out l$,

\iind so $b \apart a_1,a_2$.

\iind Choose a point $c$ such that $\B(c,a_1,a_2)$.

\iind Then $c \in a_1a_2 = l$,

\iind and, since $b \out l = a_1c$, theorem~4.33(ii) gives $\angle c{a_2}b
\smaller \angle c{a_1}b$.

\iind But both $\angle c{a_2}b$ and $\angle c{a_1}b$ are right, so this
contradicts theorem~4.37(iii).

\ind This shows that $a_1 = a_2$,

\ind and so by part~(vi) $P_1 = P_2$.

This shows that $\forall P_1,P_2\ \forall l\ \forall b\ (P_1,P_2 \perp l \and b
\in P_1,P_2 \imp P_1=P_2)$. \qed }

\theorem 4.50.

\item{(i)} $\forall c,a,d\ (\B(c,a,d) \and \seg ac \cong \seg ad \imp
\forall P\
(P \perp_a cd \iff P \text{ is the mediator of } c \text{ and } d))$

\item{(ii)} $\forall l\ \forall a\from l\ \exists!P\ P \perp_a l$

\indentedlayout{

\proof

(i)

Consider any points $c,a,d$ such that $\B(c,a,d)$ and $\seg ac \cong \seg ad$.

\ind Then $c \apart d$, so by theorem~4.47(i) there is a unique mediator of $c$
and $d$.

\ind Consider any plane $P$.

\iind Suppose $P \perp_a cd$.

\iiind Consider any point $b\from P$.

\iiiind Suppose $\seg bc \incong \seg bd$.

\iiiiind Then $\seg bc \incong \seg ac \OR \seg ad \incong \seg bd$,

\iiiiind so in both cases $a \apart b$,

\iiiiind so $\angle bac$ is right,

\iiiiind so $\angle bac \cong \angle bad$,

\iiiiind so, by theorem~4.25(ii) (side-angle-side), $\triangle bac \cong
\triangle bad$, i.e., $\seg bc \cong \seg bd$,

\iiiiind contrary to hypothesis.

\iiiind This shows that $\seg bc \cong \seg bd$.

\iiind This shows that $\forall b\from P\ \seg bc \cong \seg bd$,

\iiind so $P$ is the mediator of $c$ and $d$.

\iind This shows that $P \perp_a cd \imp P \text{ is the mediator of } c \text{
and } d$.

\iind Suppose $P$ is the mediator of $c$ and $d$.

\iiind By theorem~4.47(vi) $a \in P$,

\iiind and also $a \in cd$.

\iiind Consider any points $b\from P$ and $e\from cd$ such that $a \apart b,e$.

\iiiind Then $\seg bc \cong \seg bd$,

\iiiind so $\triangle bac \cong \triangle bad$,

\iiiind so by theorem~4.24(ii) (side-side-side) $\angle bac \cong \angle bad$,

\iiiind so $\angle bac$ and $\angle bad$ are right.

\iiiind Now, $e \sim_{a,cd} c;d$, so $e \sim_a c;d$,

\iiiind so by theorem~2.62(iv) $\angle bae = \angle bac;\angle bad$, and so is
right.

\iiind This shows that $\forall b\from P\ \forall e\from cd\ (a \apart b,e \imp
\angle bae \isright)$.

\iiind Thus $P \perp_a cd$.

\iind This shows that $(P \text{ is the mediator of } c \text{ and } d) \imp
P \perp_a cd$.

\iind Thus $P \perp_a cd \iff P \text{ is the mediator of } c \text{ and }
d$.

\ind This shows that $\forall P\ (P \perp_a cd \iff P \text{ is the mediator of
} c \text{ and } d)$.

This shows that $\forall c,a,d\ (\B(c,a,d) \and \seg ac \cong \seg ad \imp
\forall P\ (P \perp_a cd \iff P \text{ is the mediator of } c \text{ and } d))$.

\medbreak

(ii)

Consider any line $l$ and any point $a\from l$.

\ind By theorem~1.4(i) choose a point $c\from l$ such that $c \apart a$.

\ind By axiom~4.2 choose a point $d$ such that $\B(c,a,d)$ and $\seg ac \cong
\seg ad$.

\ind Then $l = ca = cd$.

\ind By theorem~4.47(i) there is a unique mediator of $c$ and $d$,

\ind and by part~(i) any plane is perpendicular to $l$ at $a$ iff it is a
mediator of $c$ and $d$,

\ind so $\exists!P\ P \perp_a l$.

This shows that $\forall l\ \forall a\from l\ \exists!P\ P \perp_a l$. \qed }

\theorem 4.51.

\item{(i)} $\forall P\ \forall l\ \forall a\ (P \perp_a l \imp \forall b\from
P\ \forall c\from l\ \seg ac,\seg ab \shortereq \seg bc)$

\item{(ii)} $\forall P\ \forall l\ \forall a\ (P \perp_a l \imp
\forall b\from P\ \forall c\from l\ (\seg ac \shorter \seg bc \iff a \apart
b))$

\item{(iii)} $\forall P\ \forall l\ \forall a\ (P \perp_a l \imp
\forall b\from P\ \forall c\from l\ (\seg ab \shorter \seg bc \iff a \apart
c))$

\item{(iv)} $\forall P,P'\ \forall l,l'\ \forall a,a'\ (P \perp_a l \and P'
\perp_{a'} l' \imp \newline \forall b\from P\ \forall c\from l\ \forall b'\from
P'\ \forall c'\from l'\ (\s ab \imp \s bc \OR \l ac))$

\item{(v)} $\forall P,P'\ \forall l,l'\ \forall a,a'\ (P \perp_a l \and P'
\perp_{a'} l' \imp \newline \forall b\from P\ \forall c\from l\ \forall b'\from
P'\ \forall c'\from l'\ (\s ac \imp \s bc \OR \l ab))$

\item{(vi)} $\forall P,P'\ \forall l,l'\ \forall a,a'\ (P \perp_a l \and P'
\perp_{a'} l' \imp \newline \forall b\from P\ \forall c\from l\ \forall b'\from
P'\ \forall c'\from l'\ (\s bc \imp \s ab \OR \s ac))$

\indentedlayout{

\proof

(i)

Consider any plane $P$, any line $l$, and any point $a$, such that $P \perp_a
l$, and any points $b \from P$ and $c \from l$.

\ind Suppose $\seg ac;\seg ab \longer \seg bc$.

\iind Then in either case $a \apart b$,

\iind so $ab \liesin P$,

\iind so by theorem~4.49(iv) $ab \perp_a l$,

\iind so by theorem~4.48(ii) $\seg ac,\seg ab \shortereq \seg bc$,

\iind contrary to hypothesis.

\ind This shows that $\seg ac,\seg ab \shortereq \seg bc$.

This shows that $\forall P\ \forall l\ \forall a\ (P \perp_a l \imp \forall
b\from P\ \forall c\from l\ \seg ac,\seg ab \shortereq \seg bc)$.

\medbreak

(ii)

Consider any plane $P$, any line $l$, and any point $a$, such that $P \perp_a
l$, and any points $b \from P$ and $c \from l$.

\ind It is immediate that $\seg ac \shorter \seg bc \imp a \apart b$.

\ind Conversely suppose $a \apart b$.

\iind Then $ab \liesin P$,

\iind so by theorem~4.49(iv) $ab \perp_a l$,

\iind so by theorem~4.48(iii) $\seg ac \shorter \seg bc$.

\ind This shows that $a \apart b \imp \seg ac \shorter \seg bc$.

This shows that $\forall P\ \forall l\ \forall a\ (P \perp_a l \imp \forall
b\from P\ \forall c\from l\ (\seg ac \shorter \seg bc \iff a \apart b))$.

\medbreak

(iii)

Consider any plane $P$, any line $l$, and any point $a$, such that $P \perp_a
l$, and any points $b \from P$ and $c \from l$.

\ind It is immediate that $\seg ab \shorter \seg bc \imp a \apart c$.

\ind Conversely suppose $a \apart c$.

\iind Then, by theorem~4.4(iv) and part~(i), $\seg aa \shorter \seg ac
\shortereq \seg bc$,

\iind so $\seg aa \shorter \seg ab \OR \seg ab \shorter \seg bc$.

\iind Suppose $\seg aa \shorter \seg ab$.

\iiind By theorem~4.4(iv) $a \apart b$,

\iiind so $ab \liesin P$,

\iiind so by theorem~4.49(iv) $ab \perp_a l$,

\iiind so by theorem~4.48(iii) $\seg ab \shorter \seg bc$.

\iind This shows that $\seg aa \shorter \seg ab \imp \seg ab \shorter \seg
bc$.

\iind Thus in both cases $\seg ab \shorter \seg bc$.

\ind This shows that $a \apart c \imp \seg ab \shorter \seg bc$.

This shows that $\forall P\ \forall l\ \forall a\ (P \perp_a l \imp \forall
b\from P\ \forall c\from l\ (\seg ab \shorter \seg bc \iff a \apart c))$.

\medbreak

(iv)

Consider any planes $P,P'$, any lines $l,l'$, and any points $a,a'$ such that $P
\perp_a l$ and $P' \perp_{a'} l'$, and any points $b\from P$, $c \from l$,
$b'\from P'$ and $c'\from l'$ such that $\s ab$.

\ind Then by theorem~4.4(i) $a' \apart b'$,

\ind so by part~(ii) $\seg{a'}{c'} \shorter \seg{b'}{c'}$,

\ind so by theorem~4.2(iii) $\seg{a'}{c'} \shorter \seg ac \OR a \apart b \OR
\seg bc \shorter \seg{b'}{c'}$.

\ind Suppose $a \apart b$.

\iind By theorem~4.49(iv) $ab \perp_a l$ and $a'b' \perp_{a'} l'$,

\iind so by theorem~4.48(v) $\s bc \OR \l ac$.

\ind This shows that $a \apart b \imp \s bc \OR \l ac$.

\ind Thus in all three cases $\s bc \OR \l ac$.

This shows that $\forall P,P'\ \forall l,l'\ \forall a,a'\ (P \perp_a l \and P'
\perp_{a'} l' \imp \newline \forall b\from P\ \forall c\from l\ \forall b'\from
P'\ \forall c'\from l'\ (\s ab \imp \s bc \OR \l ac))$.

\medbreak

(v)

Consider any planes $P,P'$, any lines $l,l'$, and any points $a,a'$ such that $P
\perp_a l$ and $P' \perp_{a'} l'$, and any points $b\from P$, $c \from l$,
$b'\from P'$ and $c'\from l'$ such that $\s ac$.

\ind By part~(i) $\seg ac \shorter \seg{a'}{c'} \shortereq \seg{b'}{c'}$,

\ind so by theorem~4.2(iii) $a \apart b \OR \seg bc \shorter \seg{b'}{c'}$.

\ind Suppose $a \apart b$.

\iind Then by theorem~4.4(v) $a' \apart b' \OR \seg{a'}{b'} \shorter \seg ab$.

\iind Suppose $a' \apart b'$.

\iiind By theorem~4.49(iv) $ab \perp_a l$ and $a'b' \perp_{a'} l'$,

\iiind so by theorem~4.48(v) $\s bc \OR \l ab$.

\iind This shows that $a' \apart b' \imp \s bc \OR \l ab$.

\iind Thus in both cases $\s bc \OR \l ab$.

\ind This shows that $a \apart b \imp \s bc \OR \l ab$.

\ind Thus in both cases $\s bc \OR \l ab$.

This shows that $\forall P,P'\ \forall l,l'\ \forall a,a'\ (P \perp_a l \and P'
\perp_{a'} l' \imp \newline \forall b\from P\ \forall c\from l\ \forall b'\from
P'\ \forall c'\from l'\ (\s ac \imp \s bc \OR \l ab))$.

\medbreak

(vi)

Consider any planes $P,P'$, any lines $l,l'$, and any points $a,a'$ such that $P
\perp_a l$ and $P' \perp_{a'} l'$, and any points $b\from P$, $c \from l$,
$b'\from P'$ and $c'\from l'$ such that $\s bc$.

\ind By part~(i) $\seg ac \shortereq \seg bc \shorter \seg{b'}{c'}$,

\ind so by theorem~4.2(iv) $\seg ac \shorter \seg{a'}{c'} \OR a' \apart b'$.

\ind Suppose $a' \apart b'$.

\iind Then by theorem~4.4(v) $a \apart b \OR \s ab$.

\iind Suppose $a \apart b$.

\iiind By theorem~4.49(iv) $ab \perp_a l$ and $a'b' \perp_{a'} l'$,

\iiind so by theorem~4.48(vi) $\s ab \OR \s ac$.

\iind This shows that $a \apart b \imp \s ab \OR \s ac$.

\iind Thus in both cases $\s ab \OR \s ac$.

\ind This shows that $a' \apart b' \imp \s ab \OR \s ac$.

\ind Thus in both cases $\s ab \OR \s ac$.

This shows that $\forall P,P'\ \forall l,l'\ \forall a,a'\ (P \perp_a l \and P'
\perp_{a'} l' \imp \newline \forall b\from P\ \forall c\from l\ \forall b'\from
P'\ \forall c'\from l'\ (\s bc \imp \s ab \OR \s ac))$. \qed }

\theorem 4.52. (Dropping a perpendicular to a plane, weak version)

\item{} $\forall P\ \forall a\!\out\! P\ \exists!b\!\apart\!a\ P \perp_b ab$

\medskip\f
(See theorem~4.63 below for the strong version.)

\indentedlayout{

\proof We begin with two lemmas, A and B.

Consider any points $c,d,e$ such that $\B(c,d,e)$ and $\seg cd \cong \seg ed$,
and any line $l$ such that $ce \perp_d l$.

\ind By theorem~1.4(i) choose a point $g\from l$ such that $d \apart g$.

\ind Then $\angle cdg$ is right,

\ind so $\angle cdg \cong \angle edg$,

\ind so by theorem~4.25(ii) (side-angle-side) $\triangle cdg \cong \triangle
edg$, i.e., $\seg cg \cong \seg eg$,

\ind and, since also $\seg cd \cong \seg ed$, theorem~4.46(i) gives $\forall
f\from l\ \seg cf \cong \seg ef$.

This shows that $\forall c,d,e\ \forall l\ (\B(c,d,e) \and \seg cd \cong \seg ed
\and ce \perp_d l \imp \forall f\from l\ {\seg cf \cong \seg ef})$.~(Lemma~A)

A special case of axiom~4.7 is $\forall d,e,f,g,g'\ (\B(d,e,f) \and \seg dg
\shorter \seg d{g'} \imp {\seg eg \shorter \seg e{g'}} \OR \seg fg \longer \seg
f{g'})$,

which implies $\forall d,e,f,g,g'\ (\B(d,e,f) \and \seg dg \shorter \seg d{g'} \
\and \seg eg \cong \seg e{g'} \imp \seg fg \longer \seg f{g'})$.~(Lemma~B)

Consider any plane $P$ and any point $a \out P$.

\ind By theorem~1.10(iv) choose a line $l\liesin P$ such that $a \out l$.

\ind By theorem~4.42 choose the point $d\from l$ such that $ad \perp_d l$.

\ind By theorem~1.4(i) choose a point $c\from l$ such that $c \apart d$.

\ind By axiom~4.2 choose a point $c^*$ such that $\B(c,d,c^*)$ and $\seg cd
\cong \seg{c^*}d$.

\ind Then $c,d,c^* \in l \liesin P$.

\ind Since $cc^* = l \perp_d ad$, lemma~A gives $\seg ca \cong \seg{c^*}a$.

\ind By theorem~4.44(i) choose the line $m\liesin P$ such that $l \perp_d m$.

\ind Then $a \out P \contains m$, so by theorem~4.42 choose the point $b\from
m$ such that $ab \perp_b m$.

\ind By theorem~2.7(i) choose a point $e\from m$ such that $e \apart d,b$.

\ind Then $e \in m \liesin P$.

\ind Since $l \perp_d m$, theorem~4.41(i,ii) give $l \apart m$ and
$l \meets_d m$,

\ind so $e \out l$,

\ind so $c,c^*,e$ are contralinear, and $cc^*e = P$.

\ind Also, since $l \perp_d m$, lemma~A gives $\seg ce \cong \seg{c^*}e$,

\ind so, since $b \in m = de$ and $\seg cd \cong \seg{c^*}d$ and $\seg ce \cong
\seg{c^*}e$, theorem~4.46(i) gives $\seg cb \cong \seg{c^*}b$.

\ind By axiom~4.2 choose a point $a^*$ such that $\B(a,b,a^*)$ and $\seg ab
\cong \seg{a^*}b$.

\ind Then, since $ab \perp_b m$, lemma~A gives $\seg ae \cong \seg{a^*}e$,

\ind so, since $d \in m = be$, theorem~4.46(i) gives $\seg ad \cong \seg{a^*}d$.

\ind Since $\seg ca \cong \seg{c^*}a$ and $\seg cb \cong \seg{c^*}b$ and
$\B(a,b,a^*)$, theorem~4.46(i) gives $\seg c{a^*} \cong \seg{c^*}{a^*}$.

\ind However, since $\B(c,d,c^*)$ and $\seg ad \cong \seg{a^*}d$, lemma~B gives
$\seg ac \shorter \seg{a^*}c \imp \seg a{c^*} \longer \seg{a^*}{c^*}$ and
$\seg{a^*}c \shorter \seg ac \imp \seg{a^*}{c^*} \longer \seg a{c^*}$,

\ind so $\seg ac \cong \seg{a^*}c$ and $\seg a{c^*} \cong \seg{a^*}{c^*}$.

\ind Hence, since $cc^*e = P$, theorem~4.46(ii) gives $\forall f\from P\ \seg af
\cong \seg{a^*}f$,

\ind i.e., $P$ is the mediator of $a$ and $a^*$,

\ind so by theorem~4.50(i) $P \perp_b aa^* = ab$;

\ind Thus $\exists b\!\apart\!a\ P \perp_b ab$.

\ind To show uniqueness consider any $b_1,b_2 \apart a$ such that $P
\perp_{b_1} ab_1$ and $P \perp_{b_2} ab_2$.

\iind Note that $b_1,b_2 \in P$, and since $a \out P$ this implies $ab_2
\liesout P$,

\iind so $ab_2 \meets_{b_2} P$.

\iind Suppose $b_1 \apart b_2$.

\iiind Choose a line $l \equiv b_1b_2 \liesin P$.

\iiind Then by theorem~4.49(iv) $l \perp_{b_1} ab_1$ and $l \perp_{b_2} ab_2$,

\iiind so by theorem~4.41(vi) $ab_1 = ab_2$,

\iiind so $b_1 \in ab_2$.

\iiind But since $ab_2 \meets_{b_2} P$ and $b_1 \apart b_2$, we have $b_1 \out
ab_2$.

\iiind This is a contradiction.

\iind This shows that $b_1 = b_2$.

\ind This shows that $\exists^{\le1} b\!\apart\!a\ P \perp_b ab$.

\ind Thus $\exists!b\!\apart\!a\ P \perp_b ab$.

This shows that $\forall P\ \forall a\!\out\!P\ \exists!b\!\apart\!a\ P \perp_b
ab$. \qed }

\theorem 4.53. (Raising a perpendicular from a plane)
$\forall P\ \forall a\from P\ \exists!l\ P \perp_a l$.

\indentedlayout{

\proof

Consider any plane $P$ and any point $a\from P$.

\ind Choose a point $b\from P$ such that $a \apart b$.

\ind By axiom~4.2 choose a point $b^*$ such that $\B(b,a,b^*)$ and $\seg ab
\cong \seg a{b^*}$.

\ind Then $b^* \in ab \liesin P$.

\ind By theorem~4.47(i) choose the plane $Q$ as the mediator of $b$ and $b^*$.

\ind Then $a \in P,Q$.

\ind Also, since $b \apart b^*$, theorem~4.4(iv) gives $\seg bb \shorter
\seg{b^*}b$,

\ind so by theorem~4.47(v) $b \out Q$,

\ind so $P \apart Q$,

\ind so $P \meets Q$,

\ind so choose the line $m$ such that $P \meets_m Q$.

\ind Then $a \in m$.

\ind By theorem~4.50(i) $Q \perp_a bb^* = ab$,

\ind so by theorem~4.49(iv) $m \perp_a ab$.

\ind Then by theorem~4.41(i) $m \apart ab$,

\ind so choose a point $e\from m$ such that $e \out ab$.

\ind Then $e \in m \liesin P$, and $a,b,e$ are contralinear,

\ind so $P = abe$.

\ind By theorem~4.44(i) choose the line $l \liesin Q$ such that $l \perp_a m$.

\ind Choose a point $d \from l$ such that $a \apart d$,

\ind and by axiom~4.2 choose a point $d^*$ such that $\B(d,a,d^*)$ and $\seg
da \cong \seg{d^*}a$.

\ind Then $d^* \in ad = l$.

\ind Since $l \perp_a m$, $\angle dae$ is right,

\ind so $\angle dae \cong \angle{d^*}ae$,

\ind so by theorem~4.25(ii) (side-angle-side) $\triangle dae \cong
\triangle{d^*}ae$, i.e., $\seg de \cong \seg{d^*}e$.

\ind Since $Q \perp_a ab$ and $d \in l \liesin Q$, theorem~4.49(iv) gives $ad
\perp_a ab$,

\ind so $\angle dab$ is right,

\ind so $\angle dab \cong \angle{d^*}ab$,

\ind so by theorem~4.25(ii) (side-angle-side) $\triangle dab \cong
\triangle{d^*}ab$, i.e., $\seg db \cong \seg{d^*}b$.

\ind Hence, since $P=abe$, theorem~4.46(ii) gives $\forall c\from P\ \seg dc
\cong \seg{d^*}c$,

\ind so $P$ is the mediator of $d$ and $d^*$,

\ind so by theorem~4.50(i) $P \perp_a dd^* = l$,

\ind so $\exists l\ P \perp_a l$.

\ind To show uniqueness consider any lines $l_1,l_2$ such that $P \perp_a
l_1,l_2$.

\iind By theorem~4.49(v) $l_1=l_2$.

\ind This shows that $\exists^{\le1} l\ P \perp_a l$.

\ind Thus $\exists!l\ P \perp_a l$.

This shows that $\forall P\ \forall a\from P\ \exists!l\ P \perp_a l$. \qed }

\theorem 4.54. $\forall P\ \forall a\out P\ \exists!b\ (a \apart b \and P \text{
is the mediator of } a \text{ and } b)$

\indentedlayout{

\proof

Consider any plane $P$ and any point $a \out P$.

\ind By theorem~4.52 choose the point $d \apart a$ such that $P \perp_d ad$.

\ind Then $a \apart d$.

\ind By axiom~4.2 choose a point $b$ such that $\B(a,d,b)$ and $\seg ad \cong
\seg bd$.

\ind Then $a \apart b$,

\ind and, by theorem~4.50(i), $P$ is the mediator of $a$ and $b$.

\ind Thus $\exists b\ (a \apart b \and P \text{ is the mediator of } a \text{
and } b)$.

\ind To show uniqueness consider any points $b_1,b_2$ such that $a \apart
b_1,b_2$ and $P$ is the mediator of $a$ and $b_1$ and the mediator of $a$ and
$b_2$.

\iind By theorem~4.38(ii) choose $d_1$ as the midpoint of $a$ and $b_1$,

\iind and choose $d_2$ as the midpoint of $a$ and $b_2$.

\iind Thus $\seg a{d_1} \cong \seg{b_1}{d_1}$ and $\seg a{d_2} \cong
\seg{b_2}{d_2}$,

\iind and by theorem~4.38(i) $\B(a,d_1,b_1)$ and $\B(a,d_2,b_2)$.

\iind By theorem~4.50(i) $P \perp_{d_1} ab_1=ad_1$ and $P \perp_{d_2}
ab_2=ad_2$,

\iind so $d_1 \in P$ and by theorem~4.52 $d_1=d_2$,

\iind so $\B(a,d_1,b_2)$,

\iind so $b_1 \sim_{d_1} b_2$.

\iind Since $P$ is the mediator of $a$ and $b_1$, and of $a$ and $b_2$, we have
$\seg{b_1}{d_1} \cong \seg a{d_1} \cong \seg{b_2}{d_1}$.

\iind Hence by theorem~4.3(iv) $b_1=b_2$.

\ind This shows that $\exists^{\le1} b\ (a \apart b \and P \text{ is the
mediator of } a \text{ and } b)$.

\ind Thus $\exists!b\ (a \apart b \and P \text{ is the mediator of } a \text{
and } b)$.

This shows that $\forall P\ \forall a\out P\ \exists!b\ (a \apart b \and P
\text{ is the mediator of } a \text{ and } b)$. \qed }

\theorem 4.55.

\item{(i)} $\forall P\ \forall l,m\ (P,l \perp m \and \exists a\ a \in P,l \imp
l \liesin P)$

\item{(ii)} $\forall P\ \forall^\#l_1,l_2 \liesin P\ \forall m\ \forall a\
(l_1,l_2 \perp_a m \imp P \perp_a m)$

\item{(iii)} $\forall P,Q\ \forall l,m\ \forall a\ (P \perp_a l \and Q \perp_a
m \imp (P \apart Q \iff l \apart m))$

\indentedlayout{

\proof

(i)

Consider any plane $P$, any lines $l,m$, such that $P,l \perp m$ and $\exists a\
a \in P,l$.

\ind Choose a point $a \in P,l$.

\ind Choose the point $b$ such that $l \perp_b m$.

\ind Choose a point $c\from m$ such that $b \apart c$.

\ind By axiom~4.2 choose a point $c^*$ such that $\B(c,b,c^*)$ and $\seg bc
\cong \seg b{c^*}$.

\ind Choose a point $d\from l$ such that $b \apart d$.

\ind Then $\angle cbd$ is right,

\ind so $\angle cbd \cong \angle{c^*}bd$,

\ind so by theorem~4.25(ii) (side-angle-side) $\triangle cbd \cong
\triangle{c^*}bd$, i.e., $\seg cd \cong \seg{c^*}d$.

\ind By theorem 4.47(i) choose the mediator plane $Q$ of $c$ and $c^*$.

\ind Thus $b,d \in Q$,

\ind and since also $b,d \in l$ this gives $l \liesin Q$.

\ind Hence $a \in l \liesin Q$.

\ind By theorem~4.50(i) $Q \perp_b cc^* = bc = m$,

\ind so, since $P \perp m$ and $a \in P,Q$, theorem~4.49(viii) gives $P=Q$.

\ind Thus $l \liesin P$.

This shows that $\forall P\ \forall l,m\ (P,l \perp m \and \exists a\ a \in P,l
\imp l \liesin P)$.

\medbreak

(ii)

Consider any plane $P$, any separate lines $l_1,l_2 \liesin P$, any line $m$,
and any point $a$ such that $l_1,l_2 \perp_a m$.

\ind Then $a \in l_1,l_2,m,P$,

\ind so $l_1 \meets_a l_2$.

\ind Choose a point $b_1\from l_1$ such that $b_1 \apart a$, and a point
$b_2\from l_2$ such that $b_2 \apart a$.

\ind Then $a,b_1,b_2 \in P$ and $b_1 \out l_2=ab_2$,

\ind so $a,b_1,b_2$ are contralinear.

\ind By theorem~4.50(ii) choose the plane $Q$ such that $Q \perp_a m$.

\ind By part~(i) $l_1,l_2 \liesin Q$,

\ind so $a,b_1,b_2 \in Q$,

\ind so $P=Q$.

\ind so $P \perp_a m$.

This shows that $\forall P\ \forall^\#l_1,l_2 \liesin P\ \forall m\ \forall a\
(l_1,l_2 \perp_a m \imp P \perp_a m)$.

\medbreak

(iii)

Consider any planes $P,Q$, any lines $l,m$, and any point $a$, such that $P
\perp_a l$ and $Q \perp_a m$.

\ind Suppose $P \apart Q$.

\iind Since $a \in P,Q$ we have $P \meets Q$,

\iind so choose the line $n$ such that $P \meets_n Q$.

\iind Then $a \in n$, so by theorem~4.50(ii) choose the plane $R$ such that $R
\perp_a n$.

\iind Since $P \perp_a l$ and $Q \perp_a m$ and $n \liesin P,Q$,
theorem~4.49(iv) gives $n \perp_a l,m$,

\iind so by part~(i) $l,m \liesin R$.

\iind By theorem~4.49(i) $n \liesout R$,

\iind so since $n \liesin P,Q$ we have $P,Q \apart R$.

\iind Since $a \in P,Q,R$, we have $P,Q \meets R$,

\iind so choose the lines $l',m'$ such that $P \meets_{l'} R$ and $Q \meets_{m'}
R$.

\iind Thus $a \in l',m'$,

\iind so by theorem~4.49(iv) $l' \perp_a l$ and $m' \perp_a m$.

\iind Choose a point $b \from l'$ such that $a \apart b$.

\iind Then $b \in P,R$.

\iind By theorem~4.49(ii) $R \meets_a n$,

\iind so $b \out n$, so $b \out Q$, so $b \out m'$,

\iind so $l' \apart m'$,

\iind so, since $l,m,l',m' \liesin R$, theorem~4.44(ii) gives $l \apart m$.

\ind This shows that $P \apart Q \imp l \apart m$.

\ind Conversely suppose $l \apart m$.

\iind Since $a \in l,m$, by theorem~1.11(ii) choose the plane $R$ such that $l,m
\liesin R$.

\iind By theorem~4.49(i) $l \liesout P$ and $m \liesout Q$,

\iind so $P,Q \apart R$.

\iind Since $a \in P,Q,R$ we have $P,Q \meets R$,

\iind so choose the lines $l',m'$ such that $P \meets_{l'} R$ and $Q
\meets_{m'} R$.

\iind Then $a \in l',m'$,

\iind so by theorem~4.49(iv) $l' \perp_a l$ and $m' \perp_a m$,

\iind so, since $l,m,l',m' \liesin R$, theorem~4.44(ii) gives $l' \apart m'$,

\iind so choose a point $b \from l'$ such that $b \out m'$.

\iind Then $b \in P,R$ but $b \out Q$,

\iind so $P \apart Q$.

\ind This shows that $l \apart m \imp P \apart Q$.

This shows that $\forall P,Q\ \forall l,m\ \forall a\ (P \perp_a l \and Q
\perp_a m \imp (P \apart Q \iff l \apart m))$. \qed }

\defn Planes $P$ and $Q$ are \i{perpendicular},
$$\eqalignno{
P \perp Q \quad
&\text{iff}\quad \exists l\ (P \perp l \and l \liesin Q) &\text{(a)} \cr
&\text{iff}\quad \exists m\ (m \liesin P \and Q \perp m) &\text{(b)} \cr
&\text{iff}\quad \exists a\ \exists l,m\ (P \perp_a l \and Q \perp_a m \and l
\perp_a m) &\text{(c)} \cr
&\text{iff}\quad \exists a\ a \in P,Q \and \forall a\from P,Q\ \exists l\
(P \perp_a l \and l \liesin Q) &\text{(d)} \cr
&\text{iff}\quad \exists a\ a \in P,Q \and \forall a\from P,Q\ \exists m\
(m \liesin P \and Q \perp_a m) &\text{(e)} \cr
&\text{iff}\quad \exists a\ a \in P,Q \and \forall a\from P,Q\ \exists l,m\
(P \perp_a l \and Q \perp_a m \and l \perp_a m) &\text{(f)} \cr
}$$

\theorem 4.56. The six definitions of $P \perp Q$ are equivalent.

\indentedlayout{

\proof Consider any planes $P$ and $Q$.

\under{(a)$\imp$(e)}

Assume $\exists l\ (P \perp l \and l \liesin Q)$, i.e, $(a)$.

\ind Choose a line $l$ such that $P \perp l$ and $l \liesin Q$.

\ind By theorem~4.49(i) $l \liesout P$,

\ind so by theorem~1.13 $P \apart Q$.

\ind Choose the point $a$ such that $P \perp_a l$.

\ind Then $a \in P$ and $a \in l \liesin Q$,

\ind so $\exists a\ a \in P,Q$.~(1)

\ind Thus $P \meets Q$, so choose the line $n$ such that $P \meets_n Q$.

\ind Then $a \in n$ and $n \liesin P,Q$.

\ind Choose a point $b\from l$ such that $a \apart b$.

\ind By axiom~4.2 choose a point $b^*$ such that $\B(b,a,b^*)$ and $\seg ab
\cong \seg a{b^*}$.

\ind Then $b,b^* \in ab=l \liesin Q$.

\ind Since $P \perp_a l = ab$, theorem~4.50(i) tells us that $P$ is the mediator
of $b$ and $b^*$.

\ind Moreover, since $n \liesin P$, theorem~4.49(iv) gives $n \perp_a l$,

\ind so theorem~4.41(i,ii) give $n \apart l$ and $n \meets_a l$,

\ind so $b \out n$.

\ind Consider any point $a'\from P,Q$.

\iind Then $a' \in n$.

\iind By theorem~4.44(i) choose the line $m'\liesin P$ such that $m' \perp_{a'}
n$.

\iind Choose a point $c\from m'$ such that $a' \apart c$.

\iind By axiom~4.2 choose a point $c^*$ such that $\B(c,a',c^*)$ and
$\seg{a'}c \cong \seg{a'}{c^*}$.

\iind Then $c,c^* \in a'c = m' \liesin P$,

\iind so $\seg bc \cong \seg{b^*}c$ and $\seg b{c^*} \cong \seg{b^*}{c^*}$,

\iind so $\triangle bac \cong \triangle{b^*}ac$ and $\triangle ba{c^*} \cong
\triangle{b^*}a{c^*}$.

\iind Also, by theorem~4.41(i,ii), $m' \apart n$ and $m' \meets_{a'} n$,

\iind so $c,c^* \out n$;

\iind but $a \in n$, so $c,c^* \apart a$.

\iind By theorem~4.24(ii) (side-side-side) $\angle bac \cong \angle{b^*}ac$ and
$\angle ba{c^*} \cong \angle{b^*}a{c^*}$,

\iind so $\angle bac$ and $\angle ba{c^*}$ are right,

\iind so by theorem~4.37(iii) $\angle bac \cong \angle ba{c^*}$.

\iind Moreover, since $m' \perp_{a'} n$, theorem~4.43 gives $\seg ac \cong \seg
a{c^*}$.

\iind Then by theorem~4.25(ii) (side-angle-side) $\triangle bac \cong \triangle
ba{c^*}$, i.e., $\seg bc \cong \seg b{c^*}$.

\iind Choose points $a_1,a_2 \in n$ such that $a_1 \apart a_2$.

\iind Since $m' \perp_{a'} n$, theorem~4.43 gives $\seg{a_1}c \cong
\seg{a_1}{c^*}$ and $\seg{a_2}c \cong \seg{a_2}{c^*}$.

\iind Since $b \out n$, the points $a_1,a_2,b$ are contralinear and in $Q$,

\iind so $Q=a_1a_2b$,

\iind so by theorem~4.46(ii) $\forall d\from Q\ \seg dc \cong \seg d{c^*}$,

\iind so $Q$ is the mediator of $c$ and $c^*$,

\iind so by theorem~4.50(i) $Q \perp_{a'} a'c=m'$.

\iind Thus $\exists m'\ (m' \liesin P \and Q \perp_{a'} m')$.

\ind This shows that $\forall a'\from P,Q\ \exists m'\ (m' \liesin P \and
Q \perp_{a'} m')$,

\ind which together with (1) gives $(e)$.

This shows that $(a) \imp (e)$.

\medbreak

\under{(e)$\imp$(f)}

Assume $\exists a\ a \in P,Q \and \forall a\from P,Q\ \exists m\ (m \liesin P
\and Q \perp_a m)$, i.e., $(e)$.

\ind Consider any point $a\from P,Q$.

\iind By hypothesis, choose a line $m$ such that $m \liesin P$ and $Q \perp_a
m$.

\iind By theorem~4.53 choose the line $l$ such that $P \perp_a l$.

\iind Since $a \in m \liesin P$, theorem~4.49(iv) gives $l \perp_a m$.

\iind Thus $\exists l,m\ (P \perp_a l \and Q \perp_a m \and l \perp_a m)$.

\ind This shows that $\forall a\from P,Q\ \exists l,m\ (P \perp_a l \and Q
\perp_a m \and l \perp_a m)$,

\ind and hence $(f)$ holds.

This shows that $(e) \imp (f)$.

\medbreak

\under{(f)$\imp$(d)}

Assume $\exists a\ a \in P,Q \and \forall a\from P,Q\ \exists l,m\ (P \perp_a l
\and Q \perp_a m \and l \perp_a m)$, i.e., $(f)$.

\ind Consider any point $a\from P,Q$.

\iind By hypothesis choose lines $l,m$ such that $P \perp_a l$ and $Q \perp_a
m$ and $l \perp_a m$.

\iind By theorem~4.55(i) $l \liesin Q$.

\iind Thus $\exists l\ (P \perp_a l \and l \liesin Q)$.

\ind This shows that $\forall a\from P,Q\ \exists l\ (P \perp_a l \and l
\liesin Q)$,

\ind and hence $(d)$ holds.

This shows that $(f) \imp (d)$.

\medbreak

\under{(d)$\imp$(a)} and \under{(e)$\imp$(b)} are immediate.

\medbreak

\under{(b)$\imp$(c)}

Assume $\exists m\ (m \liesin P \and Q \perp m)$, i.e., $(b)$.

\ind Choose a line $m$ such that $m \liesin P$ and $Q \perp m$.

\ind Choose the point $a$ such that $Q \perp_a m$.

\ind Then $a \in m \liesin P$, so by theorem~4.53 choose the line $l$ such that
$P \perp_a l$.

\ind Then by theorem~4.49(iv) $l \perp_a m$.

\ind Thus $\exists a\ \exists l,m\ (P \perp_a l \and Q \perp_a m \and l
\perp_a m)$, i.e., $(c)$.

This shows that $(b) \imp (c)$.

\medbreak

\under{(c)$\imp$(a)}

Assume $\exists a\ \exists l,m\ (P \perp_a l \and Q \perp_a m \and l \perp_a
m)$, i.e., $(c)$.

\ind Choose such a point $a$ and lines $l,m$.

\ind By theorem~4.55(i) $l \liesin Q$.

\ind Thus $\exists l\ (P \perp l \and l \liesin Q)$, i.e., $(a)$.

This shows that $(b) \imp (a)$.

\medbreak

Thus (a)--(f) are equivalent. \qed }

\defn Planes $P$ and $Q$ are \i{perpendicular at} $l$,
$$ P \perp_l Q \quad\text{iff}\quad P \perp Q \ \and\ P \meets_l Q. $$

\theorem 4.57.

\item{(i)} $\forall P,Q\ (P \perp Q \imp P \apart Q)$

\item{(ii)} $\forall P,Q\ (P \perp Q \iff \exists l\ P \perp_l Q)$

\item{(iii)} $\forall P,Q\ (P \perp Q \imp Q \perp P)$

\item{(iv)} $\forall P,Q\ \forall l,m\ \forall b\ (m \liesin
Q \and P \perp_l Q \and l \perp_b m \imp P \perp_b m)$

\item{(v)} $\forall P,Q,R\ \forall l\ (Q \meets_l R \and P \perp Q,R
\imp P \perp l)$

\item{(vi)} $\forall P,Q\ \forall l\ (P \perp Q \and P \perp l \and \exists
a\ a \in Q,l \imp l \liesin Q)$

\indentedlayout{

\proof

(i)

Consider any planes $P,Q$ such that $P \perp Q$.

\ind Choose a line $l$ such that $P \perp l$ and $l \liesin Q$.

\ind By theorem~4.49(i) $l \liesout P$,

\ind so by theorem~1.13 $P \apart Q$.

This shows that $\forall P,Q\ (P \perp Q \imp P \apart Q)$.

\medbreak

(ii)

Consider any planes $P,Q$.

\ind Suppose $P \perp Q$.

\iind By part~(i), $P \apart Q$,

\iind and by definition $\exists a\ a \in P,Q$,

\iind so $P \meets Q$,

\iind so choose the line $l$ such that $P \meets_l Q$.

\iind Then $P \perp_l Q$,

\iind so $\exists l\ P \perp_l Q$.

\ind This shows that $P \perp Q \imp \exists l\ P \perp_l Q$.

\ind Conversely, it is immediate that $\exists l\ P \perp_l Q \imp P \perp Q$.

\ind Thus $P \perp Q \iff \exists l\ P \perp_l Q$.

This shows that $\forall P,Q\ (P \perp Q \iff \exists l\ P \perp_l Q)$.

\medbreak

(iii) is immediate.

\medbreak

(iv)

Consider any planes $P,Q$, any lines $l,m$, and any point $b$ such that $m
\liesin Q$ and $P \perp_l Q$ and $l \perp_b m$.

\ind Then $P \perp Q$ and $P \meets_l Q$.

\ind By theorem~4.41(ii) $l \meets_b m$,

\ind so $b \in l,m,P,Q$.

\ind Choose a point $a \in m$ such that $a \apart b$.

\ind Then $a \in Q$ but $a \out l$, so $a \out P$.

\ind Since $P \perp Q$ choose a line $m'$ such that $P \perp_b m'$ and $m'
\liesin Q$.

\ind Since $b \in l$ and $l \liesin P$, theorem~4.49(iv) gives $l \perp_b m'$.

\ind Since $m,m' \liesin Q$ and $l \perp_b m,m'$, theorem~4.44(i) gives $m=m'$,

\ind so $P \perp_b m$.

This shows that $\forall P,Q\ \forall l,m\ \forall b\ (m \liesin Q \and P
\perp_l Q \and l \perp_b m \imp P \perp_b m)$.

\medbreak

(v)

Consider any planes $P,Q,R$ and any line $l$ such that $Q \meets_l R$ and $P
\perp Q,R$.

\ind By part~(ii) choose a line $m$ such that $P \perp_m Q$ and a line $n$
such that $P \perp_n R$.

\ind Thus $P \meets_m Q$ and $P \meets_n R$.

\ind Choose points $b_1,b_2\from m$ such that $b_1 \apart b_2$.

\ind Then $b_1,b_2 \in P,Q$.

\ind Since $P\perp Q$, choose a line $m_1$ such that $P \perp_{b_1} m_1$ and
$m_1 \liesin Q$, and choose a line $m_2$ such that $P \perp_{b_2} m_2$ and $m_2
\liesin Q$.

\ind Since $b_1 \apart b_2$ theorem~4.49(v) gives $m_1 \apart m_2$,

\ind so $m_1 \apart l \OR l \apart m_2$.

\ind Choose $m_0$ as $m_1$ or $m_2$, such that $m_0 \apart l$, and choose $b$
as $b_1$ or $b_2$ respectively.

\ind Thus $P \perp_b m_0$ and $m_0 \liesin Q$ and $b \in m$.

\ind By theorem~1.1(i) choose a point $c \from m_0$ such that $c \out l$.

\ind Then $c \in Q$, so $c \out R$.

\ind Consider any point $d \from n$.

\iind Then $d \in P,R$,

\iind so, since $P \perp R$, choose a line $n_0$ such that $P \perp_d n_0$
and $n_0 \liesin R$.

\iind Then $c \out n_0$,

\iind so $m_0 \apart n_0$,

\iind so by theorem~4.49(v) $b \apart d$.

\ind This shows that $\forall d\from n\ b \apart d$,

\ind so, by the closest-point hypothesis (lwCPH), $b \out n$,

\ind so $m \apart n$,

\ind so $m \apart l \OR l \apart n$,

\ind so choose a point $e\from l$ such that $e \out m;n$,

\ind giving $e \in Q,R$, so $e \out P$ (in both cases),

\ind so in fact $e \out m,n$.

\ind By theorem~4.42 choose the point $f\from m$ such that $ef \perp_f m$.

\ind Then $e \apart f$ and $f \in m \liesin Q$, so $ef \liesin Q$,

\ind so by part~(iv) $P \perp_f ef$.

\ind Similarly, by theorem~4.42 choose the point $g\from n$ such that $eg
\perp_g n$.

\ind Then $e \apart g$ and $g \in n \liesin R$, so $eg \liesin R$,

\ind so by part~(iv) $P \perp_g eg$.

\ind Thus by theorem~4.52 $f=g$,

\ind so $f \in m,n$, so $f \in Q,R$, so $f \in l$,

\ind so $ef = l$,

\ind so $P \perp_f l$,

\ind so $P \perp l$.

This shows that $\forall P,Q,R\ \forall l\ (Q \meets_l R \and P \perp Q,R \imp P
\perp l)$.

\medbreak

(vi)

Consider any planes $P,Q$ and any line $l$ such that $P \perp Q$ and $P \perp l$
and $\exists a\ a \in Q,l$.

\ind By part~(ii) choose a line $m$ such that $P \perp_m Q$,

\ind giving $P \meets_m Q$.

\ind Choose a point $a\from Q,l$.

\ind Choose the point $b$ such that $P \perp_b l$,

\ind giving by theorem~4.49(ii) $P \meets_b l$.

\ind Suppose $b \out Q$.

\iind Then, since $a \in Q$, we have $a \apart b$,

\iind so $a \out P$,

\iind so $a \out m$,

\iind so by theorem~4.42 choose the point $c$ such that $ac \perp_c m$.

\iind Then $c \in m \liesin P,Q$ and $ac \liesin Q$,

\iind and by theorem~4.41(ii) $ac \meets_c m$.

\iind Since $ac \liesin Q$ and $P \perp_m Q$ and $m \perp_c ac$, part~(iv)
gives $P \perp_c ac$.

\iind Since $P \perp_b l$ and $P \perp_c ac$ and $a \in l,ac$, theorem~4.49(vii)
gives $l=ac$,

\iind so by theorem~4.49(v) $b=c$.

\iind But we know $b \out Q$ and $c \in Q$.

\iind This is a contradiction.

\ind This shows that $b \in Q$.

\ind Since $b \in P,Q$ and $P \perp Q$, choose a line $l'\liesin Q$ such that
$P \perp_b l'$.

\ind We already know $P \perp_b l$, so by theorem~4.53 $l'=l$.

\ind Thus $l\liesin Q$.

This shows that $\forall P,Q\ \forall l\ (P \perp Q \and P \perp l \and \exists
a\ a \in Q,l \imp l \liesin Q)$. \qed }

\theorem 4.58. (Raising a perpendicular plane from a plane) $\forall P\
\forall l\liesin P\ \exists!Q\ P \perp_l Q$

\indentedlayout{

\proof

Consider any plane $P$ and any line $l \liesin P$.

\ind Choose a point $b\from l$.

\ind By theorem~4.53 choose the line $m$ such that $P \perp_b m$.

\ind Choose a point $a\from m$ such that $a \apart b$.

\ind By theorem~4.49(ii) $P \meets_b m$,

\ind so $a \out P$,

\ind so $a \out l$,

\ind so choose the plane $Q$ such that $a \in Q$ and $l \liesin Q$.

\ind Since $a \in Q$ and $b \in l \liesin Q$, we have $m \liesin Q$,

\ind so $P \perp Q$,

\ind and, since $a \out P$ but $a \in Q$, we have $P \apart Q$,

\ind so, since $l \liesin P,Q$, it follows that $P \meets_l Q$.

\ind Thus $P \perp_l Q$,

\ind so $\exists Q\ P \perp_l Q$.

\ind To show uniqueness consider any planes $Q_1,Q_2$ such that $P \perp_l
Q_1,Q_2$.

\iind Then $l \liesin P,Q_1,Q_2$.

\iind Suppose $Q_1 \apart Q_2$.

\iiind Then $Q_1 \meets_l Q_2$,

\iiind so by theorem~4.57(v) $P \perp l$,

\iiind so by theorem~4.49(i) $l \liesout P$,

\iiind contradicting the fact that $l \liesin P$.

\iind This shows that $Q_1 = Q_2$.

\ind This shows that $\exists^{\le1} Q\ P \perp_l Q$.

\ind Thus $\exists!Q\ P \perp_l Q$.

This shows that $\forall P\ \forall l\liesin P\ \exists!Q\ P \perp_l Q$. \qed }

\theorem 4.59.

\item{(i)} $\forall P\ \forall^\# l_1,l_2 \liesin P\ \forall m\liesin P\
(l_1,l_2 \perp m \imp l_1 \parallel l_2)$

\item{(ii)} $\forall P\ \forall^\# l_1,l_2\ (P \perp l_1,l_2 \imp l_1 \parallel
l_2)$

\item{(iii)} $\forall P\ \forall l,m,n\ (P \perp l,m \and l \meets n \imp m
\apart n)$

\indentedlayout{

\proof

(i)

Consider any plane $P$ and any lines $l_1,l_2,m\liesin P$ such that $l_1 \apart
l_2$ and $l_1,l_2 \perp m$.

\ind Choose points $b_1,b_2$ such that $l_1 \perp_{b_1} m$ and $l_2 \perp_{b_2}
m$.

\ind By theorem~4.41(v) $b_1 \apart b_2$.

\ind Consider any points $c_1 \in l_1$ and $c_2 \in l_2$.

\iind By theorem~2.28(i) $c_1 \apart c_2 \OR l_1 \meets l_2$.

\iind Suppose $l_1 \meets l_2$.

\iiind Choose a point $c \in l_1,l_2$.

\iiind Since $l_1 \perp_{b_1} m$, theorem~4.41(i,ii) give $l_1 \apart m$ and
$l_1 \meets_{b_1} m$.

\iiind Since $l_2 \perp_{b_2} m$, theorem~4.41(i,ii) give $l_2 \apart m$ and
$l_2 \meets_{b_2} m$.

\iiind Now, since $b_1 \apart b_2$, we have $c \apart b_1;b_2$,

\iiind so in either case $c \out m$, so $c \apart b_1,b_2$.

\iiind Choose a point $a$ such that $\B(a,b_1,b_2)$.

\iiind Then $a \in b_1b_2 = m$,

\iiind so by theorem~4.33(ii) $\angle a{b_2}c \smaller \angle a{b_1}c$,

\iiind which contradicts theorem~4.37(iii) since $\angle a{b_2}c$ and $\angle
a{b_1}c$ are right.

\iind This rules out $l_1 \meets l_2$.

\iind Thus the only possible case is $c_1 \apart c_2$.

\ind This shows that $\forall c_1\from l_1\ \forall c_2\from l_2\ c_1 \apart
c_2$,

\ind hence $l_1 \parallel l_2$.

This shows that $\forall P\ \forall l_1,l_2,m \liesin P\ (l_1 \apart l_2 \and
l_1,l_2 \perp m \imp l_1 \parallel l_2)$.

\medbreak

(ii)

Consider any plane $P$ and any lines $l_1,l_2$ such that $l_1 \apart l_2$ and $P
\perp l_1,l_2$.

\ind Choose points $b_1,b_2$ such that $P \perp_{b_1} l_1$ and $P \perp_{b_2}
l_2$.

\ind By theorem~4.49(v) $b_1 \apart b_2$.

\ind By theorem~4.49(ii) $P \meets_{b_1} l_1$,

\ind so $b_2 \out l_1$,

\ind so choose the plane $Q$ such that $b_2 \in Q$ and $l_1 \liesin Q$.

\ind Note that $b_1 \in l_1 \liesin Q$, so $b_1b_2 \liesin Q$.

\ind Since $P \perp l_1$ and $l_1 \liesin Q$, we have $P \perp Q$,

\ind so choose a line $l_2'$ such that $P \perp_{b_2} l_2'$ and $l_2' \liesin
Q$.

\ind By the uniqueness part of theorem~4.53, $l_2=l_2'$,

\ind so $l_2 \liesin Q$.

\ind Since $b_1b_2 \liesin P$, theorem~4.49(iv) gives
$l_1 \perp_{b_1} b_1b_2$ and $l_2 \perp_{b_2} b_1b_2$,

\ind so, since $l_1,l_2,b_1b_2 \liesin Q$, part~(i) gives $l_1 \parallel l_2$.

This shows that $\forall P\ \forall^\# l_1,l_2\ (P \perp l_1,l_2 \imp l_1
\parallel l_2)$.

\medbreak

(iii)

Consider any plane $P$ and any lines $l,m,n$ such that $P \perp l,m$ and $l
\meets n$.

\ind Choose the point $a$ such that $l \meets_a n$.

\ind Now, $l \apart n$, so $l \apart m \OR m \apart n$.

\ind Suppose $l \apart m$.

\iind By part~(ii) $l \parallel m$,

\iind so by theorem~2.32 $a \out m$,

\iind so $m \apart n$.

\ind This shows that $l \apart m \imp m \apart n$.

\ind Thus in either case $m \apart n$.

This shows that $\forall P\ \forall l,m,n\ (P \perp l,m \and l \meets n \imp m
\apart n)$. \qed }

\theorem 4.60.

\item{(i)} $\forall l_1,l_2,m\ \forall^\# b_1,b_2\ (l_1 \perp_{b_1} m \and l_2
\perp_{b_2} m \imp \forall c\ c \out l_1;l_2)$

\item{(ii)} $\forall^\#P_1,P_2\ \forall l\ (P_1,P_2 \perp l \imp P_1 \parallel
P_2)$

\item{(iii)} $\forall P\ \forall l,m\ (l \liesout P \and P,l \perp m \imp P
\parallel l)$

\indentedlayout{

\proof

(i)

Consider any lines $l_1,l_2,m$ and any separate points $b_1,b_2$ such that $l_1
\perp_{b_1} m$ and $l_2 \perp_{b_2} m$.

\ind By theorem~4.41(i,ii) $l_1,l_2\apart m$ and $l_1 \meets_{b_1} m$ and
$l_2 \meets_{b_2} m$.

\ind By theorem~1.11(ii) choose the plane $P_1$ such that $l_1,m \liesin P_1$
and the plane $P_2$ such that $l_2,m \liesin P_2$.

\ind By theorem~4.44(i) choose the line $l_2'\liesin P_1$ such that $l_2'
\perp_{b_2} m$.

\ind By theorem~4.41(v) $l_1 \apart l_2'$,

\ind so by theorem~4.59(i) $l_1 \parallel l_2'$.

\ind Consider any point $c$.

\iind By theorem~2.32 $c \out l_1;l_2'$.

\iind Suppose $c \out l_2'$.

\iiind Then $c \out l_2 \OR l_2 \apart l_2'$.

\iiind Suppose $l_2 \apart l_2'$.

\iiiind Since $b_2 \in l_2,l_2'$, use theorem~1.11(ii) to choose the plane $Q$
such that $l_2,l_2' \liesin Q$.

\iiiind Since $l_2,l_2' \perp_{b_2} m$ theorem~4.55(ii) gives $Q \perp_{b_2} m$,

\iiiind so by theorem~4.49(ii) $Q \meets_{b_2} m$,

\iiiind so $b_1 \out Q$,

\iiiind so, since $b_1 \in P_1$, this gives $P_1 \apart Q$,

\iiiind so $P_1 \meets_{l_2'} Q$.

\iiiind Since $l_2 \apart l_2'$ choose a point $a \in l_2$ such that $a \out
l_2'$.

\iiiind Then $a \in P_2,Q$, so $a \out P_1$,

\iiiind so $P_1 \apart P_2$,

\iiiind so $P_1 \meets_m P_2$.

\iiiind Since $b_1 \apart b_2$ we have $c \apart b_1;b_2$,

\iiiind and since $l_1 \meets_{b_1} m$ and $l_2 \meets_{b_2} m$ this gives
$c \out l_1;l_2;m$,

\iiiind and since $P_1 \meets_m P_2$ this gives $c \out l_1;l_2;P_1;P_2$,

\iiiind and since $l_1 \liesin P_1$ and $l_2 \liesin P_2$ this gives $c \out
l_1;l_2$.

\iiind This shows that $l_2 \apart l_2' \imp c \out l_1;l_2$.

\iiind Thus in both cases $c \out l_1;l_2$.

\iind This shows that $c \out l_2' \imp c \out l_1;l_2$.

\iind Thus in both cases $c \out l_1;l_2$.

\ind This shows that $\forall c\ c \out l_1;l_2$.

This shows that $\forall l_1,l_2,m\ \forall^\# b_1,b_2\ (l_1 \perp_{b_1} m \and
l_2 \perp_{b_2} m \imp \forall c\ c \out l_1;l_2)$.

\medbreak

(ii)

Consider any separate planes $P_1,P_2$ and any line $l$ such that $P_1,P_2 \perp
l$.

\ind Choose points $b_1,b_2$ such that $P_1 \perp_{b_1} l$ and $P_2
\perp_{b_2} l$.

\ind By theorem~4.49(vi) $b_1 \apart b_2$.

\ind By theorem~4.49(ii) $P_1 \meets_{b_1} l$ and $P_2 \meets_{b_2} l$.

\ind So $b_2 \out P_1$ and $b_1 \out P_2$.

\ind Consider any points $c_1\from P_1$ and $c_2\from P_2$.

\iind Then $b_1 \apart c_1 \OR c_1 \out P_2$ and $b_2 \apart c_2 \OR c_2 \out
P_1$.

\iind If $c_1 \out P_2$ then $c_1 \apart c_2$.

\iind If $c_2 \out P_1$ then $c_2 \apart c_1$.

\iind Suppose $b_1 \apart c_1$ and $b_2 \apart c_2$.

\iiind By theorem~4.49(iv) $b_1c_1 \perp_{b_1} l$ and $b_2c_2 \perp_{b_2} l$,

\iiind so by part~(i) $\forall c\ c \out b_1c_1;b_2c_2$,

\iiind so $c_1 \out b_2c_2$,

\iiind so $c_1 \apart c_2$.

\iind This shows that $b_1 \apart c_1 \and b_2 \apart c_2 \imp c_1 \apart c_2$.

\iind Hence in all cases $c_1 \apart c_2$.

\ind This shows that $\forall c_1\from P_1\ \forall c_2\from P_2\ c_1 \apart
c_2$,

\ind i.e., $P_1 \parallel P_2$.

This shows that $\forall^\#P_1,P_2\ \forall l\ (P_1,P_2 \perp l \imp P_1
\parallel P_2)$.

\medbreak

(iii)

Consider any plane $P$ and any lines $l,m$ such that $l \liesout P$ and $P,l
\perp m$.

\ind Choose the point $a$ such that $l \perp_a m$.

\ind By theorem~4.50(ii) choose the plane $Q$ such that $Q \perp_a m$.

\ind Since $a \in Q,l$ and $Q,l \perp m$, theorem~4.55(i) gives $l \liesin Q$,

\ind so since $l \liesout P$ theorem~1.13 gives $P \apart Q$,

\ind so by part~(ii) $P \parallel Q$,

\ind so by theorem~2.36(v) $P \parallel l$.

This shows that $\forall P\ \forall l,m\ (l \liesout P \and P,l \perp m \imp P
\parallel l)$. \qed }

\theorem 4.61.

\item{(i)} $\forall P,Q\ \forall l,m\ (P \perp l \perp m \perp Q \imp P \apart
Q)$

\item{(ii)} $\forall P,Q\ \forall l,m\ (P \perp l \perp Q \perp m \imp m
\liesout P)$

\indentedlayout{

\proof

(i)

Consider any planes $P,Q$ and any lines $l,m$ such that $P \perp l \perp m \perp
Q$.

\ind Since $Q \perp m$ theorem~4.49(i) gives $m \liesout Q$,

\ind so by theorem~1.13 $m \liesout P \OR P \apart Q$.

\ind Suppose $m \liesout P$.

\iind Since $P,m \perp l$ theorem~4.60(iii) gives $P \parallel m$.

\iind Choose the point $a$ such that $Q \perp_a m$.

\iind Then $a \in Q,m$,

\iind so $a \out P$,

\iind so $P \apart Q$.

\ind This shows that $m \liesout P \imp P \apart Q$.

\ind Hence in both cases $P\apart Q$.

This shows that $\forall P,Q\ \forall l,m\ (P \perp l \perp m \perp Q \imp P
\apart Q)$.

\medbreak

(ii)

Consider any planes $P,Q$ and any lines $l,m$ such that $P \perp l \perp Q \perp
m$.

\ind Since $Q \perp m$ theorem~4.49(i) gives $m \liesout Q$,

\ind so by theorem~1.13 $m \liesout P \OR P \apart Q$.

\ind Suppose $P \apart Q$.

\iind Since $P,Q \perp l$ theorem~4.60(ii) gives $P \parallel Q$.

\iind Choose the point $a$ such that $Q \perp_a m$.

\iind Then $a \in Q,m$,

\iind so $a \out P$,

\iind so $m \liesout P$.

\ind This shows that $P \apart Q \imp m \liesout P$.

\ind Hence in both cases $m \liesout P$.

This shows that $\forall P,Q\ \forall l,m\ (P \perp l \perp Q \perp m \imp m
\liesout P)$. \qed }

\theorem 4.62.

\item{(i)} $\forall^\# a,b\ \forall l\ \forall c,d\from l\ (c \apart a \and
l \perp_d ab \imp (\angle bac \acute \iff b \sim_a d))$

\item{(ii)} $\forall^\# a,b\ \forall l\ \forall c,d\from l\ (c \apart a \and l
\perp_d ab \imp (\angle bac \obtuse \iff \B(b,a,d)))$

\item{(iii)} $\forall^\# a,b\ \forall l\ \forall c,d\from l\ (c \apart a \and l
\perp_d ab \imp (\angle bac \isright \iff d = a))$

\item{(iv)} $\forall l\ \forall a,b,c\ (a \apart b,c \and b,c \in l \and l
\perp_b ab \imp \angle bac \acute)$

\item{(v)} $\forall^\# a,b,c\ (\angle abc \isright \imp \angle bac \acute)$

\indentedlayout{

\proof

(i)

Consider any separate points $a,b$, any line $l$, and any points $c,d\from l$,
such that $c \apart a$ and $l \perp_d ab$.

\ind By axiom~4.2 choose a point $b^*$ such that $\B(b,a,b^*)$ and $\seg ab
\cong \seg a{b^*}$.

\ind Choose the mediator plane $P$ of $b$ and $b^*$.

\ind By theorem~4.50(i) $P \perp_a bb^* = ab$,

\ind so by theorem~4.49(i) $ab \liesout P$,

\ind and $P \meets_a ab$.

\ind Suppose $\angle bac$ is acute.

\iind Then $\angle bac \smaller \angle{b^*}ac$,

\iind so by theorem~4.24(i) (side-side-side) $\seg bc \shorter \seg{b^*}c$,

\iind so by theorem~4.47(iii) $b \sim_P c$,

\iind so $c \out P$,

\iind so $l \liesout P$,

\iind so, since $P,l \perp ab$, theorem~4.60(iii) gives $P \parallel l$,

\iind so by theorem~2.37(iii) $c \sim_P d$.

\iind Thus $b \sim_P c \sim_P d$,

\iind so by theorem~2.23(v) $b \sim_a d$.

\ind This shows that $\angle bac \acute \imp b \sim_a d$.

\ind Conversely, suppose $b \sim_a d$.

\iind By theorem~2.23(v) $b \sim_P d$,

\iind so $d \out P$,

\iind so $l \liesout P$,

\iind so, since $P,l \perp ab$, theorem~4.60(iii) gives $P \parallel l$,

\iind so by theorem~2.37(iii) $c \sim_P d$.

\iind Thus $b \sim_P d \sim_P c$,

\iind so by theorem~4.47(iii) $\seg bc \shorter \seg{b^*}c$,

\iind so by theorem~4.25(i) (side-angle-side) $\angle bac \smaller
\angle{b^*}ac$,

\iind so $\angle bac$ is acute.

\ind This shows that $b \sim_a d \imp \angle bac \acute$.

This shows that $\forall^\# a,b\ \forall l\ \forall c,d\from l\ (c \apart a \and
l \perp_d ab \imp (\angle bac \acute \iff b \sim_a d))$.

\medbreak

(ii)

Consider any separate points $a,b$, any line $l$, and any points $c,d\from l$,
such that $c \apart a$ and $l \perp_d ab$.

\ind By axiom~4.2 choose a point $b^*$ such that $\B(b,a,b^*)$ and $\seg ab
\cong \seg a{b^*}$.

\ind Choose the mediator plane $P$ of $b$ and $b^*$.

\ind By theorem~4.50(i) $P \perp_a bb^* = ab$,

\ind so by theorem~4.49(i,ii) $ab \liesout P$ and $P \meets_a ab$.

\ind Suppose $\angle bac$ is obtuse.

\iind Then $\angle bac \bigger \angle{b^*}ac$,

\iind so by theorem~4.24(i) (side-side-side) $\seg bc \longer \seg{b^*}c$,

\iind so by theorem~4.47(ii,iii) $b \simapart_P b^* \sim_P c$,

\iind so $c \out P$,

\iind so $l \liesout P$,

\iind so, since $P,l \perp ab$, theorem~4.60(iii) gives $P \parallel l$,

\iind so by theorem~2.37(iii) $c \sim_P d$.

\iind Thus $b \simapart_P c \sim_P d$,

\iind so choose a point $a' \from P$ such that $\B(b,a',d)$.

\iind Since $a' \in bd = ab$ and $P \meets_a ab$, this gives $a'=a$,

\iind so $\B(b,a,d)$.

\ind This shows that $\angle bac \obtuse \imp \B(b,a,d)$.

\ind Conversely, suppose $\B(b,a,d)$.

\iind Since $P \meets_a ab$ this gives $b,d \out P$,

\iind so $b \simapart_P d$,

\iind and also $l \liesout P$,

\iind so, since $P,l \perp ab$, theorem~4.60(iii) gives $P \parallel l$,

\iind so by theorem~2.37(iii) $c \sim_P d$.

\iind Thus $b \simapart_P d \sim_P c$,

\iind so by theorem~4.47(iv) $\seg bc \longer \seg{b^*}c$,

\iind so by theorem~4.25(i) (side-angle-side) $\angle bac \bigger
\angle{b^*}ac$,

\iind so $\angle bac$ is obtuse.

\ind This shows that $\B(b,a,d) \imp \angle bac \obtuse$.

This shows that $\forall^\# a,b\ \forall l\ \forall c,d\from l\ (c \apart a \and
l \perp_d ab \imp (\angle bac \obtuse \iff \B(b,a,d)))$.

\medbreak

(iii)

Consider any separate points $a,b$, any line $l$, and any points $c,d\from l$,
such that $c \apart a$ and $l \perp_d ab$.

\ind Note that $b,a,d \in ab$.

\ind We have
$$\eqqalign\ {
\angle bac \acute \OR \angle bac \obtuse
&\iff b \sim_a d \OR B(b,a,d) &\text{by parts~(i,ii)}\cr
&\iff b \sim_{a,ab} d \OR b \simapart_{a,ab} d &\cr
&\iff d \apart a &\text{by theorem~2.20(v),}\cr
}$$

\ind so
$$\eqqalign\quad{
\angle bac \isright
&\iff \NOT\,\angle bac \acute \and \NOT\,\angle bac \obtuse
&\text{by theorem~4.37(v)}\cr
&\iff d = a. &\cr
}$$

This shows that $\forall^\# a,b\ \forall l\ \forall c,d\from l\ (c \apart a \and
l \perp_d ab \imp (\angle bac \isright \iff d = a))$.

\medbreak

(iv)

Consider any line $l$ and any points $a,b,c$ such that $a \apart b,c$ and $b,c
\in l$ and $l \perp_b ab$.

\ind We have $b \sim_a b$,

\ind so choosing $d \equiv b$ in part~(i) tells us that $\angle bac$ is acute.

This shows that $\forall l\ \forall a,b,c\ (a \apart b,c \and b,c \in l \and l
\perp_b ab \imp \angle bac \acute)$.

\medbreak

(v)

Consider any separate points $a,b,c$ such that $\angle abc$ is right.

\ind Choosing $l \equiv bc$, part~(iv) tells us that $\angle bac$ is acute.

This shows that $\forall^\# a,b,c\ (\angle abc \isright \imp \angle bac
\acute)$. \qed }

\theorem 4.63. (Dropping a perpendicular to a plane, strong version)

$\forall P\ \forall a\ \exists!l\ ({a \in l} \and P \perp l)$

\indentedlayout{

\proof

Consider any plane $P$ and any point $a$.

\ind Choose contralinear points $b_1,b_2,b_3\from P$.

\ind By theorem~1.5(v) $a,b_1,b_2$ or $a,b_2,b_3$ or $a,b_1,b_3$ are
contralinear,

\ind so choose points $b,c$ as two of $b_1,b_2,b_3$ such that $a,b,c$ are
contralinear.

\ind Then $b,c \in P$ and $b \apart c$, so $bc \liesin P$, and $a \out bc$.

\ind By theorem~4.58 choose the plane $Q$ such that $P \perp_{bc} Q$.

\ind Then $P \meets_{bc} Q$,

\ind so $a \out P;Q$.

\ind Theorem~4.52 gives $a \out P \imp \exists b\ P \perp_b ab$,

\ind or in other words $a \out P \imp \exists l\ (a \in l \and P \perp l)$.

\ind Suppose $a \out Q$.

\iind Since $P \perp Q$ and $b,c \in P,Q$, choose a line $m_0$ such that
$P \perp_b m_0$ and $m_0 \liesin Q$, and choose a line $n_0$ such that $P
\perp_c n_0$ and $n_0 \liesin Q$.

\iind Then $a \out m_0,n_0$,

\iind so choose the plane $R$ such that $a \in R$ and $m_0 \liesin R$,

\iind and choose the plane $S$ such that $a \in S$ and $n_0 \liesin S$.

\iind Note that $P \perp R,S$,

\iind so by theorem~4.57(ii) choose a line $m$ such that $P \perp_m R$.

\iind Now, $c \out ab$,

\iind so $c \out m \OR m \apart ab$.

\iind Suppose $c \out m$.

\iiind Now, $P \meets_m R$ and $c \in P$, so $c \out R$,

\iiind and $c \in n_0 \liesin S$, so $R \apart S$,

\iiind but $a \in R,S$, so choose the line $l$ such that $R \meets_l S$.

\iiind Then $a \in l$,

\iiind and by theorem~4.57(v) $P \perp l$,

\iiind so $\exists l\ (a \in l \and P \perp l)$.

\iind This shows that $c \out m \imp \exists l\ (a \in l \and P \perp l)$.

\iind Suppose $m \apart ab$.

\iiind Since $b \in P$ and $b \in m_0 \liesin R$ and $P \meets_m R$, we have $b
\in m$,

\iiind and so $a \out m$,

\iiind but $a \in R$, so $a \out P$,

\iiind so by theorem~4.52 $\exists b\!\apart\!a\ P \perp_b ab$,

\iiind so $\exists l\ (a \in l \and P \perp l)$.

\iind This shows that $m \apart ab \imp \exists l\ (a \in l \and P \perp
l)$.

\iind Thus in both cases $\exists l\ (a \in l \and P \perp l)$.

\ind This shows that $a \out Q \imp \exists l\ (a \in l \and P \perp l)$.

\ind Thus in both cases $\exists l\ (a \in l \and P \perp l)$.

\ind To show uniqueness consider any lines $l_1,l_2$ such that $a \in l_1,l_2$
and $P \perp l_1,l_2$.

\iind By theorem~4.49(vii) $l_1=l_2$.

\ind This shows that $\exists^{\le1} l\ (a \in l \and P \perp l)$.

\ind Thus $\exists!l\ (a \in l \and P \perp l)$.

This shows that $\forall P\ \forall a\ \exists!l\ (a \in l \and P \perp l)$.
\qed }

\theorem 4.64. (Dropping a perpendicular to a line)

\item{(i)} $\forall l\ \forall a\ \exists!P\ (a \in P \and P \perp l)$

\item{(ii)} $\forall P\ \forall l \liesin P\ \forall a\from P\ \exists!m
\liesin P\ (a \in m \and m \perp l)$

\indentedlayout{

\proof

(i)

Consider any line $l$ and any point $a$.

\ind By theorem~1.4(iii) choose a point $b\out l$.

\ind By theorem~1.11(i) choose the plane $Q$ such that $b \in Q$ and $l \liesin
Q$.

\ind By theorem~4.58 choose the plane $R$ such that $Q \perp_l R$.

\ind Thus $Q \meets_l R$.

\ind By theorem~4.63 choose the line $m$ such that $a \in m$ and $Q \perp m$.

\ind Choose the point $c$ such that $Q \perp_c m$.

\ind By theorem~4.63 choose the line $n$ such that $c \in n$ and $R \perp n$.

\ind Choose the point $d$ such that $R \perp_d n$.

\ind Since $R \perp Q$ and $R \perp n$ and $c \in Q,n$, theorem~4.57(vi) gives
$n \liesin Q$.

\ind So $d \in n \liesin Q$,

\ind so $d \in l$.

\ind By theorem~4.50(ii) choose the plane $P$ such that $P \perp_d l$.

\ind Since $l \liesin R$ and $R \perp_d n$, theorem~4.49(iv) gives $l \perp_d
n$,

\ind so by theorem~4.55(i) $n \liesin P$,

\ind so $c \in n \liesin P$.

\ind Since $l \liesin Q$ and $P \perp l$, we have $Q \perp P$,

\ind so, since $Q \perp m$ and $c \in P,m$, theorem~4.57(vi) gives $m \liesin
P$,

\ind so $a \in m \liesin P$.

\ind Thus $\exists P\ (a \in P \and P \perp l)$.

\ind Theorem~4.49(viii) says that $\exists^{\le1}P\ (a \in P \and P \perp l)$.

\ind Hence $\exists!P\ (a \in P \and P \perp l)$.

This shows that $\forall l\ \forall a\ \exists!P\ (a \in P \and P \perp l)$.

\medbreak

(ii)

Consider any plane $P$, any line $l \liesin P$, and any point $a \from P$.

\ind By part~(i) choose the plane $Q$ such that $a \in Q$ and $Q \perp l$.

\ind Choose the point $b$ such that $Q \perp_b l$.

\ind By theorem~4.49(i) $l \liesout Q$,

\ind but $l \liesin P$, so $P \apart Q$,

\ind so, since $a \in P,Q$, choose the line $m$ such that $P \meets_m Q$.

\ind Then $a \in m$.

\ind Since $b \in l \liesin P$ and $b \in Q$, we also have $b \in m$,

\ind so by theorem~4.49(iv) $m \perp_b l$.

\ind Thus $\exists m\liesin P\ (a \in m \and m \perp l)$.

\ind To show uniqueness consider any lines $m_1,m_2\liesin P$ such that $a \in
m_1,m_2$ and $m_1,m_2 \perp l$.

\iind By theorem~4.41(vi) $m_1=m_2$.

\ind This shows that $\exists^{\le1} m\liesin P\ (a \in m \and m \perp l)$.

\ind Thus $\exists!m \liesin P\ (a \in m \and m \perp l)$.

This shows that $\forall P\ \forall l \liesin P\ \forall a\from P\ \exists!m
\liesin P\ (a \in m \and m \perp l)$. \qed }

\theorem 4.65.

\item{(i)} $\forall P,Q\ \forall l\ (l \liesout P \and P,l \perp Q \imp l
\parallel P)$

\item{(ii)} $\forall P,Q_1,Q_2\ \forall l_1,l_2\ (P \perp_{l_1} Q_1 \and P
\perp_{l_2} Q_2 \imp (l_1 \apart l_2 \iff Q_1 \apart Q_2))$

\indentedlayout{

\proof

(i)

Consider any planes $P,Q$ and any line $l$ such that $l \liesout P$ and $P,l
\perp Q$.

\ind Choose the point $a$ such that $l \perp_a Q$.

\ind Choose the line $m$ such that $P \perp_m Q$.

\ind Since $a \in Q$ and $m \liesin Q$ use theorem~4.64(ii) to choose the line
$n \liesin Q$ such that $a \in n$ and $n \perp m$.

\ind Choose the point $b$ such that $n \perp_b m$.

\ind Since $a \in n \liesin Q$ and $l \perp_a Q$, theorem~4.49(iv) gives $l
\perp_a n$.

\ind Since $n \liesin Q$ and $P \perp_m Q$ and $n \perp_b m$, theorem~4.57(iv)
gives $P \perp_b n$.

\ind Since $l \liesout P$ and $P,l \perp n$, theorem~4.60(iii) gives $l
\parallel P$.

This shows that $\forall P,Q\ \forall l\ (l \liesout P \and P,l \perp Q \imp l
\parallel P)$.

\medbreak

(ii)

Consider any planes $P,Q_1,Q_2$ and any lines $l_1,l_2$ such that $P \perp_{l_1}
Q_1$ and $P \perp_{l_2} Q_2$.

\ind Then $P \meets_{l_1} Q_1$ and $P \meets_{l_2} Q_2$.

\ind Suppose $l_1 \apart l_2$.

\iind Choose a point $a \from l_1$ such that $a \out l_2$.

\iind Then $a \in P,Q_1$ but $a \out Q_2$,

\iind so $Q_1 \apart Q_2$.

\ind This shows that $l_1 \apart l_2 \imp Q_1 \apart Q_2$.

\ind Suppose $Q_1 \apart Q_2$.

\iind Choose a point $a \from Q_1$ such that $a \out Q_2$.

\iind By theorem~4.63 choose the line $m$ such that $a \in m$ and $P \perp m$.

\iind By theorem~4.57(vi) $m \liesin Q_1$.

\iind Choose the point $b$ such that $P \perp_b m$.

\iind Since $a \in m$ and $a \out Q_2$ we have $m \liesout Q_2$,

\iind so by part~(i) $m \parallel Q_2$,

\iind so $b \out Q_2$,

\iind so $b \out l_2$;

\iind but $b \in P$ and $b \in m \liesin Q_1$, so $b \in l_1$;

\iind thus $l_1 \apart l_2$.

\ind This shows that $Q_1 \apart Q_2 \imp l_1 \apart l_2$.

This shows that $\forall P,Q_1,Q_2\ \forall l_1,l_2\ (P \perp_{l_1} Q_1 \and P
\perp_{l_2} Q_2 \imp (l_1 \apart l_2 \iff Q_1 \apart Q_2))$. \qed }

\theorem 4.66.

\item{(i)} $\forall P_1,P_2\ \forall a,b_1,b_2\ (a \apart b_1,b_2 \and ab_1
\perp_{b_1} P_1 \and ab_2 \perp_{b_2} P_2 \imp (b_1 \apart b_2 \iff P_1 \apart
P_2))$

\item{(ii)} $\forall P\ \forall l_1,l_2\liesin P\ \forall a,b_1,b_2\from
P\ (a \apart b_1,b_2 \and ab_1 \perp_{b_1} l_1 \and ab_2 \perp_{b_2} l_2 \imp
(b_1 \apart b_2 \iff l_1 \apart l_2))$

\indentedlayout{

\proof

(i)

Consider any planes $P_1,P_2$ and any points $a,b_1,b_2$ such that $a \apart
b_1,b_2$ and $ab_1 \perp_{b_1} P_1$ and $ab_2 \perp_{b_2} P_2$.

\ind Suppose $b_1 \apart b_2$.

\iind By axiom~4.2 choose a point $c_1$ such that $\B(a,b_1,c_1)$ and $\seg
a{b_1} \cong \seg{c_1}{b_1}$.

\iind By theorem~4.50(i) $P_1$ is the mediator of $a$ and $c_1$.

\iind Since $b_1 \apart b_2$ theorem~4.4(iv) (positive line segments) gives
$\seg{b_1}{b_1} \shorter \seg{b_1}{b_2}$,

\iind so by theorem~4.10(i) $\seg a{b_1} \shorter \seg a{b_2} \OR
\seg{c_1}{b_1} \shorter \seg{c_1}{b_2}$.

\iind Suppose $\seg{c_1}{b_1} \shorter \seg{c_1}{b_2}$.

\iiind Then $\seg a{b_1} \cong \seg{c_1}{b_1} \shorter \seg{c_1}{b_2}$,

\iiind so $\seg a{b_1} \shorter \seg a{b_2} \OR \seg a{b_2} \shorter
\seg{c_1}{b_2}$,

\iiind where by theorem~4.47(v) $\seg a{b_2} \shorter \seg{c_1}{b_2} \imp b_2
\out P_1 \imp P_1 \apart P_2$,

\iiind so $\seg a{b_1} \shorter \seg a{b_2} \OR P_1 \apart P_2$.

\iind This shows that $\seg{c_1}{b_1} \shorter \seg{c_1}{b_2} \imp
\seg a{b_1} \shorter \seg a{b_2} \OR P_1 \apart P_2$.

\iind Thus $\seg a{b_1} \shorter \seg a{b_2} \OR P_1 \apart P_2$.

\iind Similarly (swapping 1 and 2 subscripts) we show $\seg a{b_2} \shorter
\seg a{b_1} \OR P_1 \apart P_2$.

\iind Thus $P_1 \apart P_2$.

\ind This shows that $b_1 \apart b_2 \imp P_1 \apart P_2$.

\ind Conversely suppose $P_1 \apart P_2$.

\iind By axiom~4.2 choose a point $a^*$ such that $\B(a,b_1,a^*)$ and $\seg
a{b_1} \cong \seg{a^*}{b_1}$.

\iind By theorem~4.50(i) $P_1$ is the mediator of $a$ and $a^*$.

\iind Since $P_1 \apart P_2$ choose a point $c \in P_2$ such that $c \out P_1$.

\iind Then $c \apart b_2 \OR b_2 \out P_1$,

\iind where $b_2 \out P_1 \imp b_1 \apart b_2$.

\iind Suppose $c \apart b_2$.

\iiind By axiom~4.2 choose a point $c^*$ such that $\B(c,b_2,c^*)$ and
$\seg{b_2}c \cong \seg{b_2}{c^*}$.

\iiind Now $\angle a{b_2}c$ is right,

\iiind so $\angle a{b_2}c \cong \angle a{b_2}{c^*}$,

\iiind so by theorem~4.25(ii) (side-angle-side) $\triangle a{b_2}c \cong
\triangle a{b_2}{c^*}$,

\iiind so $\seg ac \cong \seg a{c^*}$.

\iiind Since $c \out P_1$ theorem~4.47(v) gives $\seg ac \incong \seg{a^*}c$,

\iiind so $\seg ac \shorter \seg{a^*}c \OR \seg ac \longer \seg{a^*}c$.

\iiind Suppose $\seg ac \shorter \seg{a^*}c$.

\iiiind By axiom~4.7 $\seg a{b_2} \shorter \seg{a^*}{b_2} \OR \seg a{c^*}
\longer \seg{a^*}{c^*}$.

\iiiind By theorem~4.47(v) $\seg a{b_2} \shorter \seg{a^*}{b_2} \imp b_2
\out P_1 \imp b_1 \apart b_2$.

\iiiind Suppose $\seg a{c^*} \longer \seg{a^*}{c^*}$.

\iiiiind Then $\seg{a^*}c \longer \seg ac \cong \seg a{c^*} \longer
\seg{a^*}{c^*}$,

\iiiiind so since $\seg{b_2}c \cong \seg{b_2}{c^*}$ and $\seg ac \cong \seg
a{c^*}$ theorem~4.46(iv) gives $a^* \out ab_2$,

\iiiiind so $b_2 \out aa^*$;

\iiiiind but $b_1 \in aa^*$, so $b_1 \apart b_2$.

\iiiind This shows that $\seg a{c^*} \longer \seg{a^*}{c^*} \imp b_1 \apart
b_2$.

\iiiind Thus in both cases $b_1 \apart b_2$.

\iiind This shows that $\seg ac \shorter \seg{a^*}c \imp b_1 \apart b_2$.

\iiind Similarly, swapping $\shorter$ and $\longer$, we show
$\seg ac \longer \seg{a^*}c \imp b_1 \apart b_2$.

\iiind Thus in both cases $b_1 \apart b_2$.

\iind This shows that $c \apart b_2 \imp b_1 \apart b_2$.

\iind Thus in both cases $b_1 \apart b_2$.

\ind This shows that $P_1 \apart P_2 \imp b_1 \apart b_2$.

This shows that $\forall P_1,P_2\ \forall a,b_1,b_2\ (a \apart b_1,b_2 \and ab_1
\perp_{b_1} P_1 \and ab_2 \perp_{b_2} P_2 \imp (b_1 \apart b_2 \iff P_1 \apart
P_2))$.

\medbreak

(ii)

Consider any plane $P$, any lines $l_1,l_2\liesin P$, and any points
$a,b_1,b_2\from P$, such that $a \apart b_1,b_2$ and $ab_1 \perp_{b_1} l_1$ and
$ab_2 \perp_{b_2} l_2$.

\ind By theorem~4.50(ii) choose the plane $Q_1$ such that $ab_1 \perp_{b_1}
Q_1$ and the plane $Q_2$ such that $ab_2 \perp_{b_2} Q_2$.

\ind By part~(i) $b_1 \apart b_2 \iff Q_1 \apart Q_2$.

\ind Since $ab_1 \liesin P$ and $ab_1 \perp Q_1$ we have $P \perp Q_1$;

\ind since $ab_2 \liesin P$ and $ab_2 \perp Q_2$ we have $P \perp Q_2$.

\ind By theorem~4.57(i) $P \apart Q_1,Q_2$,

\ind By theorem~4.55(i) $l_1 \liesin Q_1$ and $l_2 \liesin Q_2$,

\ind so since $l_1,l_2 \liesin P$ this gives $P \meets_{l_1} Q_1$ and $P
\meets_{l_2} Q_2$.

\ind Thus $P \perp_{l_1} Q_1$ and $P \perp_{l_2} Q_2$,

\ind so by theorem~4.65(ii) $l_1 \apart l_2 \iff Q_1 \apart Q_2$.

\ind Thus $b_1 \apart b_2 \iff Q_1 \apart Q_2 \iff l_1 \apart l_2$.

This shows that $\forall P\ \forall l_1,l_2\liesin P\ \forall a,b_1,b_2\from P\
(a \apart b_1,b_2 \and ab_1 \perp_{b_1} l_1 \and ab_2 \perp_{b_2} l_2 \imp (b_1
\apart b_2 \iff l_1 \apart l_2))$. \qed }

\theorem 4.67. (Isosceles triangles)

\item{(i)} $\forall^\# a,b,c\ (\seg ab \cong \seg ac \imp \angle abc \cong
\angle acb)$

\item{(ii)} $\forall^\text{cl} a,b,c\ (\angle abc \cong \angle acb \imp \seg ab
\cong \seg ac)$

\item{(iii)} $\forall^\# a,b,c\ (\seg ab \cong \seg ac \imp \angle abc \acute)$

\indentedlayout{

\proof

(i)

Consider any separate points $a,b,c$ such that $\seg ab \cong \seg ac$.

\ind Then $\triangle abc \cong \triangle acb$,

\ind so by theorem~4.24(ii) (side-side-side) $\angle abc \cong \angle acb$.

This shows that $\forall^\# a,b,c\ (\seg ab \cong \seg ac \imp \angle abc \cong
\angle acb)$.

\medbreak

(ii)

Consider any contralinear points $a,b,c$ such that $\angle abc \cong \angle
acb$.

\ind Then by theorem~4.34(iv) (angle-side-angle) $\triangle abc \cong
\triangle acb$,

\ind so $\seg ab \cong \seg ac$.

This shows that $\forall^\text{cl} a,b,c\ (\angle abc \cong \angle acb \imp \seg
ab \cong \seg ac)$.

\medbreak

(iii)

Consider any separate points $a,b,c$ such that $\seg ab \cong \seg ac$.

\ind By theorem~4.50(ii) choose the plane $P$ such that $P \perp_b bc$.

\ind By theorem~1.10(ii) choose a point $d \from P$ such that $b \apart d$.

\ind Then by axiom~4.2 choose a point $e$ such that $\B(d,b,e)$ and $\seg ab
\cong \seg eb$.

\ind Then $e \in bd \liesin P$,

\ind so $\angle ebc$ is right,

\ind and by theorem~4.51(iii) $\seg eb \shorter \seg ec$,

\ind so $\seg ac \cong \seg ab \cong \seg eb \shorter \seg ec$,

\ind so by theorem~4.25(i) (side-angle-side) $\angle abc \smaller \angle ebc$,

\ind so by theorem~4.37(i) $\angle abc$ is acute.

This shows that $\forall^\# a,b,c\ (\seg ab \cong \seg ac \imp \angle abc
\acute)$. \qed }

\theorem 4.68. (Bisecting an angle)

\item{(i)} $\forall^\text{cl} a,b,c\ \exists d\from\angle abc\ (d \out ba,bc
\and \angle abd \cong \angle dbc)$

\item{(ii)} $\forall a,b,c,d_1,d_2\ (b \apart a,c,d_1,d_2 \and d_1,d_2 \in
\angle abc \and \angle ab{d_1} \cong \angle{d_1}bc \and \angle ab{d_2} \cong
\angle{d_2}bc \imp \angle ab{d_1} \cong \angle ab{d_2} \cong \angle{d_1}bc \cong
\angle{d_2}bc)$

\indentedlayout{

\proof

(i)

Consider any contralinear points $a,b,c$.

\ind By theorem~4.11 choose points $a^*$ and $c^*$ such that $\B(b,a^*,a)$ and
$\B(b,c^*,c)$ and $\seg b{a^*} \cong \seg b{c^*}$.

\ind Then $c \out ab = a^*b$, so $a^* \out bc=bc^*$, so $a^* \apart c^*$ and
$b \out a^*c^*$,

\ind so by theorem~4.47(i) choose the mediator plane $P$ of $a^*$ and $c^*$.

\ind By theorem~4.47(ii) $a^* \simapart_P c^*$,

\ind so choose a point $d\from P$ such that $\B(a^*,d,c^*)$.

\ind Then by theorem~2.67 $d \in \angle{a^*}b{c^*} = \angle abc$.

\ind Now, $b \out a^*c^* = a^*d = c^*d$,

\ind so $a^*,c^* \out bd$,

\ind so $d \out ba^* = ba$ and $d \out bc^* = bc$,

\ind so $d \apart b$.

\ind Since $P$ is the mediator, $\seg{a^*}d \cong \seg{c^*}d$,

\ind so $\triangle b{a^*}d \cong \triangle b{c^*}d$,

\ind so
$$\eqqalign\quad{
\angle abd &= \angle{a^*}bd &\text{since $\B(b,a^*,a)$}\cr
&\cong \angle{c^*}bd &\text{by theorem~4.24(i) (side-side-side)}\cr
&= \angle cbd &\text{since $\B(b,c^*,c)$}\cr
&\cong \angle dbc &\text{by theorem~4.19(i).}\cr
}$$

\ind Thus $\exists d\from\angle abc\ (d \out ba,bc \and
\angle abd \cong \angle dbc)$.

This shows that $\forall^\text{cl} a,b,c\ \exists d\from\angle abc\ (d \out
ba,bc \and \angle abd \cong \angle dbc)$.

\medbreak

(ii)

Consider any points $a,b,c,d_1,d_2$ such that $b \apart a,c,d_1,d_2$ and
$d_1,d_2 \in \angle abc$ and $\angle ab{d_1} \cong \angle{d_1}bc$ and $\angle
ab{d_2} \cong \angle{d_2}bc$.

\ind Suppose $\angle ab{d_1} \bigger \angle ab{d_2}$.

\iind Then by theorem~4.29(ii) (subtraction of angles) $\angle{d_1}bc \smaller
\angle{d_2}bc$,

\iind and so $\angle ab{d_1} \cong \angle{d_1}bc \smaller
\angle{d_2}bc \cong \angle ab{d_2}$,

\iind contrary to hypothesis.

\ind This shows that $\angle ab{d_1} \smallereq \angle ab{d_2}$.

\ind Similarly $\angle ab{d_2} \smallereq \angle ab{d_1}$.

\ind Hence $\angle ab{d_1} \cong \angle ab{d_2}$,

\ind so $\angle{d_1}bc \cong \angle ab{d_1} \cong \angle ab{d_2} \cong
\angle{d_2}bc$.

This shows that $\forall a,b,c,d_1,d_2\ (b \apart a,c,d_1,d_2 \and d_1,d_2 \in
\angle abc \and \angle ab{d_1} \cong \angle{d_1}bc \and \newline \angle ab{d_2}
\cong \angle{d_2}bc \imp \angle ab{d_1} \cong \angle ab{d_2} \cong \angle{d_1}bc
\cong \angle{d_2}bc)$. \qed }

\theorem 4.69. (Incentre of a triangle)
$$\eqalign{
\forall^\text{cl} a,b,c\ \exists a^*,b^*,c^*,d\ (
&\B(b,a^*,c)
\and \B(c,b^*,a) \and \B(a,c^*,b) \and d \in \int_{abc} \triangle abc \and
\cr&
\seg d{a^*} \cong \seg d{b^*} \cong \seg c{d^*}
\and
da^* \perp_{a^*} bc \and db^* \perp_{b^*} ca \and dc^* \perp_{c^*} ab
\kern-0.3pt\and\kern-0.3pt
\cr&
\angle bad \cong \angle cad \and \angle cbd \cong \angle abd \and
\angle acd \cong \angle bcd)
}$$

\indentedlayout{

\proof

Consider any contralinear points $a,b,c$.

\ind Choose the plane $P \equiv abc$.

\ind By theorem~4.68(i) choose a point $e\from\angle bac$ such that $e \out
ab,ac$ and $\angle bae \cong \angle cae$.

\ind By theorem~2.64 $e \in abc \equiv P$.

\ind By theorem~2.68 $c \sim_{ab,P} e$ and $b \sim_{ac,P} e$,

\ind so by theorem~2.24(ii) $b \simapart_{ae,P} c$,

\ind so choose a point $a^\dagger \from ae$ such that $\B(b,a^\dagger,c)$.

\ind Note that $a^\dagger \in ae \liesin P$.

\ind Since $c \out ab$ and $b \out ac$ theorem~2.17(vii) gives
$c \sim_{ab,P} a^\dagger$ and $b \sim_{ac,P} a^\dagger$,

\ind so $a^\dagger \apart a$ and $aa^\dagger=ae$, so $b \simapart_{aa^\dagger,P}
c$,

\ind and $a^\dagger \sim_{ab,P} c \sim_{ab,P} e$.

\ind Since $e \out ab$ we have $ae \apart ab$,

\ind so by theorem~2.23(vi) $a^\dagger \sim_a e$,

\ind so by theorem~2.62(iv) $\angle ba{a^\dagger} = \angle bae \cong \angle cae
= \angle ca{a^\dagger}$.

\ind Similarly, swapping $a$ and $b$, we find a point $b^\dagger \in P$ such
that $\B(a,b^\dagger,c)$ and $b^\dagger \apart b$ and $c \sim_{ab,P} b^\dagger$
and $a \sim_{bc,P} b^\dagger$ and $a \simapart_{bb^\dagger,P} c$ and $\angle
ab{b^\dagger} \cong \angle cb{b^\dagger}$.

\ind Since $\B(b,a^\dagger,c)$ and $c \out bb^\dagger$, theorem~2.17(vii) gives
$a^\dagger \sim_{bb^\dagger,P} c$,

\ind giving $a \simapart_{bb^\dagger,P} c \sim_{bb^\dagger,P} a^\dagger$,

\ind so choose a point $d \from bb^\dagger$ such that $\B(a,d,a^\dagger)$.

\ind Similarly, since $\B(a,b^\dagger,c)$ and
$c \out aa^\dagger$, theorem~2.17(vii) gives $b^\dagger \sim_{aa^\dagger,P} c$,

\ind giving $b \simapart_{aa^\dagger,P} c \sim_{aa^\dagger,P} b^\dagger$,

\ind so choose a point $d' \from aa^\dagger$ such that $\B(b,d',b^\dagger)$.

\ind Thus $d,d' \in aa^\dagger,bb^\dagger$.

\ind But since $a \out bb^\dagger$ we have $aa^\dagger \apart bb^\dagger$,

\ind so $d=d'$.

\ind Thus $\B(a,d,a^\dagger)$ and $\B(b,d,b^\dagger)$,

\ind and $d \in aa^\dagger \liesin P$,

\ind and by theorem~2.62(v) $\angle abd = \angle ab{b^\dagger} \cong \angle
cb{b^\dagger} = \angle cbd$ and $\angle bad = \angle ba{a^\dagger} \cong\angle
ca{a^\dagger} = \angle cad$.

\ind Choose a point $b'$ such that $\B(b',a,b)$.

\ind Then $b' \in ab \liesin P$,

\ind and since $c \out ab=ab'$ we have $b,b' \out ac$, so $b \simapart_{ac,P}
b'$.

\ind Since $\B(a,d,a^\dagger)$ and $a \out bc$ and $a^\dagger \in bc$,
theorem~2.17(vii) gives $a \sim_{bc,P} d$.

\ind Since $\B(b,d,b^\dagger)$ and $b \out ac$ and $b^\dagger \in ac$,
theorem~2.17(vii) gives $b \sim_{ac,P} d$.

\ind This gives $d \sim_{ac,P} b \simapart_{ac,P} b'$.

\ind Since $\B(a,d,a^\dagger)$ and $a^\dagger \out ab$,
theorem~2.17(vii) gives $a^\dagger \sim_{ab,P} d$,

\ind giving $c \sim_{ab,P} a^\dagger \sim_{ab,P} d$,

\ind Thus we have shown $d \in \int_P \triangle abc$.

\ind Since $ab=ab'$ we can say $c \sim_{ab',P} d$.

\ind Hence by theorem~2.24(ii) $c \sim_{ad,P} b'$,

\ind so since $d \simapart_{ac,P} b'$ theorem~4.30(ii) gives
$\angle cad \smaller \angle{b'}ad$.

\ind This gives $\angle bad \cong \angle cad \smaller \angle{b'}ad$,

\ind so by definition $\angle bad$ is acute.

\ind Similarly, swapping $a$ and $b$, we show that $\angle abd$ is acute.

\ind We have $d \out bc,ac,ab$, so by theorem~4.42 choose the points
$a^*,b^*,c^*$ such that $da^* \perp_{a^*} bc$ and $db^* \perp_{b^*} ac$ and
$dc^* \perp_{c^*} ab$.

\ind Then $a^* \in bc \liesin P$ and $b^* \in ac \liesin P$ and $c^* \in ab
\liesin P$.

\ind Since $\angle bad$ is acute theorem~4.62(i) gives $b \sim_a c^*$.

\ind Since $\angle abd$ is acute theorem~4.62(i) gives $a \sim_b c^*$.

\ind Thus by theorem~2.23(x) $\B(a,c^*,b)$.

\ind Also, $\angle cad \cong \angle bad$, which is acute, so by theorem~4.62(i)
$c \sim_a b^*$,

\ind and $\angle cbd \cong \angle abd$, which is acute, so by theorem~4.62(i)
$c \sim_b a^*$.

\ind By theorem~2.61(iv) $\angle{b^*}ad = \angle cad \cong \angle bad =
\angle{c^*}ad$,

\ind and $\angle a{b^*}d \cong \angle a{c^*}d$ (both are right),

\ind and by theorem~4.37(xv) $a,b^*,d$ are contralinear,

\ind so by theorem~4.34(v) (angle-side-angle) $\triangle{b^*}ad \cong
\triangle{c^*}ad$,

\ind so $\seg d{b^*} \cong \seg d{c^*}$.

\ind Similarly by theorem~2.61(iv) $\angle{a^*}bd = \angle cbd \cong \angle abd
= \angle{c^*}bd$,

\ind and $\angle b{a^*}d \cong \angle b{c^*}d$ (both are right),

\ind and by theorem~4.37(xv) $b,a^*,d$ are contralinear,

\ind so by theorem~4.34(v) (angle-side-angle) $\triangle{a^*}bd \cong
\triangle{c^*}bd$,

\ind so $\seg d{a^*} \cong \seg d{c^*}$.

\ind Thus $\seg d{a^*} \cong \seg d{c^*} \cong \seg d{b^*}$.

\ind Since $da^* \perp_{a^*} bc$ and $db^* \perp_{b^*} ac$ and $bc \apart ac$,
theorem~4.66(ii) gives $a^* \apart b^*$,

\ind so $a^* \apart c \OR c \apart b^*$.

\ind Suppose $a^* \apart c$.

\iind By theorem~4.48(iii) $\seg d{a^*} \shorter \seg dc$,

\iind so $\seg d{b^*} \cong \seg d{a^*} \shorter \seg dc$,

\iind so $b^* \apart c$.

\ind This shows that $a^* \apart c \imp b^* \apart c$.

\ind Similarly $b^* \apart c \imp a^* \apart c$.

\ind Thus in fact $a^*,b^* \apart c$,

\ind so $a \out bc = a^*c$ and $b \out ac = b^*c$,

\ind so $a^* \out ac$ and $b^* \out bc$,

\ind so $a^* \sim_{ac,P} d \OR a^* \simapart_{ac,P} d$ and $b^* \sim_{bc,P} d
\OR b^* \simapart_{bc,P} d$.

\ind Suppose $a^* \simapart_{ac,P} d$.

\iind Choose a point $f \in ac$ such that $\B(a^*,f,d)$.

\iind By theorem~4.48(ii) and theorem~4.3(ii) $\seg d{b^*} \shortereq \seg df
\shorter \seg d{a^*}$.

\ind This shows that $a^* \simapart_{ac,P} d \imp \seg d{b^*} \shorter
\seg d{a^*}$.

\ind Similarly $b^* \simapart_{bc,P} d \imp \seg d{a^*} \shorter
\seg d{b^*}$.

\ind But in fact $\seg d{a^*} \cong \seg d{b^*}$, so $b^* \sim_{bc,P} d$ and
$a^* \sim_{ac,P} d$,

\ind so $b^* \sim_{bc,P} d \sim_{bc,P} a$ and $a^* \sim_{ac,P} d \sim_{ac,P} b$,

\ind so since $ac \apart bc$ theorem~2.23(vi) gives $b^* \sim_c a$ and $a^*
\sim_c b$,

\ind so since $c \sim_a b^*$ and $c \sim_b a^*$ theorem~2.23(x) gives
$\B(c,b^*,a)$ and $\B(b,a^*,c)$.

\ind Thus $\angle d{b^*}c$ and $\angle d{a^*}c$ are right,

\ind i.e., $db^* \perp_{b^*} b^*c$ and $da^* \perp_{a^*} a^*c$,

\ind so since $\seg d{b^*} \cong \seg d{a^*}$ theorem~4.48(iv) gives
$\seg{b^*}c \cong \seg{a^*}c$,

\ind so $\triangle d{b^*}c \cong \triangle d{a^*}c$,

\ind so by theorem~2.62(v) $\angle acd = \angle{b^*}cd \cong \angle{a^*}cd
\cong \angle bcd$.

\ind Thus $\exists a^*,b^*,c^*,d\ (\B(b,a^*,c)
\and \B(c,b^*,a) \and \B(a,c^*,b) \and d \in \int_{abc} \triangle abc \and {\seg
d{a^*} \cong \seg d{b^*} \cong \seg c{d^*}} \and da^* \perp_{a^*} bc \and db^*
\perp_{b^*} ca \and dc^* \perp_{c^*} ab \and \angle bad \cong \angle cad \and
\angle cbd \cong \angle abd \and {\angle acd \cong \angle bcd})$.

This proves the theorem. \qed }

\defn For any line $l$ and any point $a$, the \i{orthogonal projection} of $a$
onto $l$, $\pi_l(a)$, is defined as follows. By theorem~4.64(i) there is a
unique plane $P$ such that $a \in P$ and $P \perp l$. By theorem~4.49(iii) there
is a unique point $b$ such that $P \perp_b l$. Define $\pi_l(a) \equiv b$.

\theorem 4.70.

\item{(i)} $\forall l\ \forall a\from l\ \pi_l(a)=a$

\item{(ii)} $\forall l\ \forall a\ (a \apart \pi_l(a) \iff a \out l)$

\item{(iii)} $\forall P\ \forall m\ \forall a\ (a \in P \and P
\perp m \imp \forall b\ (b \out P \iff \pi_m(b) \apart \pi_m(a)))$

\item{(iv)} $\forall l,m\ \forall a,b\ (a \in m \and l \perp_b m \imp
\pi_l(a) = b)$

\item{(v)} $\forall l\ \forall a\out l\ \forall a^*\ (a^* = \pi_l(a)
\imp aa^* \perp_{a^*} l)$

\indentedlayout{

\proof

(i)

Consider any line $l$ and any point $a\from l$.

\ind By theorem~4.50(ii) choose the plane $P$ such that $P \perp_a l$.

\ind By theorem~4.64(i) this is the unique plane such that $a \in P$ and $P
\perp l$.

\ind So by definition $\pi_l(a)=a$.

This shows that $\forall l\ \forall a\from l\ \pi_l(a)=a$.

\medbreak

(ii)

Consider any line $l$ and any point $a$.

\ind Choose the plane $P$ such that $a \in P$ and $P \perp_{\pi_l(a)} l$.

\ind By theorem~4.49(ii) $P \meets_{\pi_l(a)} l$,

\ind so $a \apart \pi_l(a) \iff a \out P;l \iff a \out l$.

This shows that $\forall l\ \forall a\ (a \apart \pi_l(a) \iff a \out l)$.

\medbreak

(iii)

Consider any plane $P$, any line $m$, and any point $a$, such that $a \in P$ and
$P \perp m$.

\ind Thus $P \perp_{\pi_m(a)} m$.

\ind Consider any point $b$.

\iind Choose the plane $Q$ such that $b \in Q$ and $Q \perp_{\pi_m(b)} m$.

\iind Suppose $b \out P$.

\iiind Then $Q \apart P$,

\iiind so by theorem~4.49(vi) $\pi_m(b) \apart \pi_m(a)$.

\iind This shows that $b \out P \imp \pi_m(b) \apart \pi_m(a)$.

\iind Conversely suppose $\pi_m(b) \apart \pi_m(a)$.

\iiind By theorem~4.49(vi) $Q \apart P$,

\iiind so by theorem~4.60(ii) $Q \parallel P$,

\iiind so $b \out P$.

\iind This shows that $\pi_m(b) \apart \pi_m(a) \imp b \out P$.

\ind This shows that $\forall b\ (b \out P \iff \pi_m(b) \apart \pi_m(a))$.

This shows that $\forall P\ \forall m\ \forall a\ (a \in P \and P \perp m \imp
\forall b\ (b \out P \iff \pi_m(b) \apart \pi_m(a)))$.

(iv)

Consider any lines $l,m$ and any points $a,b$, such that $a \in m$ and $l
\perp_b m$.

\ind Choose the plane $P$ such that $P \perp_b l$.

\ind Since $b \in P,m$ theorem~4.55(i) gives $m \liesin P$,

\ind so $a \in m \liesin P$,

\ind so by definition $\pi_l(a) = b$.

This shows that $\forall l,m\ \forall a,b\ (a \in m \and l \perp_b m \imp
\pi_l(a) = b)$.

\medbreak

(v)

Consider any line $l$, any point $a\out l$, and the point $a^* = \pi_l(a)$.

\ind Choose the plane $P$ such that $a \in P$ and $P \perp_{a^*} l$.

\ind By part~(ii) $a \apart a^*$.

\ind Choose a point $b \from l$ such that $a^* \apart b$.

\ind Then $\angle a{a^*}b$ is right,

\ind so $aa^* \perp_{a^*} l$.

This shows that $\forall l\ \forall a\out l\ \forall a^*\ (a^* = \pi_l(a) \imp
aa^* \perp_{a^*} l)$. \qed }

\theorem 4.71.

\item{(i)} $\forall m\ \forall a,b\ (\pi_m(a) \apart \pi_m(b) \imp a \apart b)$

\item{(ii)} $\forall l,m\ \forall a,b,c,d \from l\ (\pi_m(c) \apart
\pi_m(d) \imp (a \apart b \imp \pi_m(a) \apart \pi_m(b)))$

\item{(iii)} $\forall l,m\ \forall a,b,c \from l\
(\B(\pi_m(a),\pi_m(b),\pi_m(c)) \imp \B(a,b,c))$

\item{(iv)} $\forall l,m\ \forall a,b,c,d,e \from l\ (\pi_m(d) \apart \pi_m(e)
\imp (\B(a,b,c) \imp \B(\pi_m(a),\pi_m(b),\pi_m(c))))$

\item{(v)} $\forall l,m\ \forall a,b,c,d,e \from l\
(\pi_m(a) \sim_{\pi_m(b)} \pi_m(c) \imp a \sim_b c)$

\item{(vi)} $\forall l,m\ \forall a,b,c,d,e \from l\ (\pi_m(d) \apart \pi_m(e)
\imp (a \sim_b c \imp \pi_m(a) \sim_{\pi_m(b)} \pi_m(c)))$

\item{(vii)} $\forall l,m\ \forall a,b,c,d,e,f\from l\ (\pi_m(e) \apart \pi_m(f)
\imp (\T(a,b,c,d) \imp \newline 
\T(\pi_m(a),\pi_m(b),\pi_m(c),\pi_m(d))))$

\indentedlayout{

\proof

(i)

Consider any line $m$ and any points $a,b$ such that $\pi_m(a) \apart \pi_m(b)$.

\ind Choose the plane $P$ such that $a \in P$ and $P \perp_{\pi_m(a)} m$.

\ind By theorem~4.70(iii) $b \out P$,

\ind so $a \apart b$.

This shows that $\forall m\ \forall a,b\ (\pi_m(a) \apart \pi_m(b) \imp a \apart
b)$.

\medbreak

(ii)

Consider any lines $l,m$ and any points $a,b,c,d\from l$ such that $\pi_m(c)
\apart \pi_m(d)$ and $a \apart b$.

\ind Now $\pi_m(c) \apart \pi_m(a) \OR \pi_m(a) \apart \pi_m(d)$.

\ind Suppose $\pi_m(c) \apart \pi_m(a)$.

\iind Choose the planes $P,Q$ such that $a \in P$ and $c \in Q$ and
$P \perp_{\pi_m(a)} m$ and $Q \perp_{\pi_m(c)} m$.

\iind By theorem~4.49(vi) $Q \apart P$,

\iind so by theorem~4.60(ii) $Q \parallel P$,

\iind so $c \out P$,

\iind so $l \liesout P$,

\iind so $P \meets_a l$,

\iind so $b \out P$,

\iind so by theorem~4.70(iii) $\pi_m(a) \apart \pi_m(b)$.

\ind This shows that $\pi_m(c) \apart \pi_m(a) \imp \pi_m(a) \apart \pi_m(b)$.

\ind Similarly $\pi_m(a) \apart \pi_m(d) \imp \pi_m(a) \apart \pi_m(b)$.

\ind Thus in both cases $\pi_m(a) \apart \pi_m(b)$.

This shows that $\forall l,m\ \forall a,b,c,d \from l\ (\pi_m(c) \apart \pi_m(d)
\imp (a \apart b \imp \pi_m(a) \apart \pi_m(b)))$.

\medbreak

(iii)

Consider any lines $l,m$ and any points $a,b,c\from l$ such that
$\B(\pi_m(a),\pi_m(b),\pi_m(c))$.

\ind Choose the planes $P,Q,R$ such that $a \in P$ and $b \in Q$ and $c \in R$
and $P \perp_{\pi_m(a)} m$ and $Q \perp_{\pi_m(b)} m$ and $R \perp_{\pi_m(c)}
m$.

\ind Then $Q \meets_{\pi_m(b)} m$,

\ind so $\pi_m(a),\pi_m(c) \out Q$,

\ind so $\pi_m(a) \simapart_Q \pi_m(c)$.

\ind By theorem~4.49(vi) $P,R \apart Q$,

\ind so by theorem~4.60(ii) $P,R \parallel Q$,

\ind so by theorem~2.37(i) $a \sim_Q \pi_m(a)$ and $c \sim_Q \pi_m(c)$.

\ind Thus $a \sim_Q \pi_m(a) \simapart_Q \pi_m(c) \sim_Q c$.

\ind Since $P \parallel Q$ we have $a \out Q$, so $l \liesout Q$, so $Q \meets_b
l$,

\ind so by theorem~2.19(ii) $a \simapart_{bl} c$,

\ind i.e., $\B(a,b,c)$.

This shows that $\forall l,m\ \forall a,b,c \from l\
(\B(\pi_m(a),\pi_m(b),\pi_m(c)) \imp \B(a,b,c))$.

\medbreak

(iv)

Consider any lines $l,m$ and any points $a,b,c,d,e \from l$ such that $\pi_m(d)
\apart \pi_m(e)$ and $\B(a,b,c)$.

\ind Then $\apart\!(a,b,c)$, so by part~(ii)
$\apart\!(\pi_m(a),\pi_m(b),\pi_m(c))$,

\ind so by axiom~2.6 $\B(\pi_m(a),\pi_m(b),\pi_m(c)) \OR
\B(\pi_m(c),\pi_m(a),\pi_m(b)) \OR \B(\pi_m(b),\pi_m(c),\pi_m(a))$.

\ind By part~(iii) $\B(\pi_m(c),\pi_m(a),\pi_m(b)) \imp \B(c,a,b)$

\ind and $\B(\pi_m(b),\pi_m(c),\pi_m(a)) \imp \B(b,c,a)$,

\ind but we are assuming $\B(a,b,c)$,

\ind so the only possible case is $\B(\pi_m(a),\pi_m(b),\pi_m(c))$.

This shows that $\forall l,m\ \forall a,b,c,d,e \from l\ (\pi_m(d) \apart
\pi_m(e) \imp (\B(a,b,c) \imp \B(\pi_m(a),\pi_m(b),\pi_m(c))))$.

\medbreak

(v)

Consider any lines $l,m$ and any points $a,b,c,d,e \from l$ such that $\pi_m(a)
\sim_{\pi_m(b)} \pi_m(c)$.

\ind Choose the planes $P,Q,R$ such that $a \in P$ and $b \in Q$ and $c \in R$
and $P \perp_{\pi_m(a)} m$ and $Q \perp_{\pi_m(b)} m$ and $R \perp_{\pi_m(c)}
m$.

\ind Then $Q \meets_{\pi_m(b)} m$,

\ind so by theorem~2.23(v) $\pi_m(a) \sim_Q \pi_m(c)$.

\ind By theorem~4.49(vi) $P,R \apart Q$,

\ind so by theorem~4.60(ii) $P,R \parallel Q$,

\ind so by theorem~2.37(i) $a \sim_Q \pi_m(a)$ and $c \sim_Q \pi_m(c)$.

\ind Thus $a \sim_Q \pi_m(a) \sim_Q \pi_m(c) \sim_Q c$.

\ind Since $P \parallel Q$ we have $a \out Q$, so $l \liesout Q$, so
$Q \meets_b l$,

\ind so by theorem~2.23(v) $a \sim_b c$.

This shows that $\forall l,m\ \forall a,b,c,d,e \from l\ (\pi_m(a)
\sim_{\pi_m(b)} \pi_m(c) \imp a \sim_b c)$.

\medbreak

(vi)

Consider any lines $l,m$ and any points $a,b,c,d,e \from l$ such that $\pi_m(d)
\apart \pi_m(e)$ and $a \sim_b c$.

\ind Choose a point $f$ such that $\B(f,b,a)$ and $\B(f,b,c)$.

\ind Then $f \in l$,

\ind and by part~(iv) $\B(\pi_m(f),\pi_m(b),\pi_m(a))$ and
$\B(\pi_m(f),\pi_m(b),\pi_m(c))$,

\ind so $\pi_m(a) \sim_{\pi_m(b)} \pi_m(c)$.

This shows that $\forall l,m\ \forall a,b,c,d,e \from l\ (\pi_m(d) \apart
\pi_m(e) \imp (a \sim_b c \imp \pi_m(a) \sim_{\pi_m(b)} \pi_m(c)))$.

\medbreak

(vii)

Consider any lines $l,m$ and any points $a,b,c,d,e,f\from l$ such that $\pi_m(e)
\apart \pi_m(f)$ and $\T(a,b,c,d)$.

\ind Choose points $e,f$ such that $\B(e,a,b)$ and $\B(a,b,f)$ and $\B(e,c,d)$
and $\B(c,d,f)$.

\ind By part~(iv) $\B(\pi_m(e),\pi_m(a),\pi_m(b))$ and
$\B(\pi_m(a),\pi_m(b),\pi_m(f))$ and $\B(\pi_m(e),\pi_m(c),\pi_m(d))$ and
$\B(\pi_m(c),\pi_m(d),\pi_m(f))$,

\ind so $\T(\pi_m(a),\pi_m(b),\pi_m(c),\pi_m(d))$.

This shows that $\forall l,m\ \forall a,b,c,d,e,f\from l\ (\pi_m(e) \apart
\pi_m(f) \imp (\T(a,b,c,d) \imp \newline
\T(\pi_m(a),\pi_m(b),\pi_m(c),\pi_m(d))))$. \qed }

\theorem 4.72.

\item{(i)} $\forall Q\ \forall l\ \forall a\ (Q \perp l \and a \out Q \imp a
\sim_Q \pi_l(a))$

\item{(ii)} $\forall P\ \forall l,m\liesin P\ \forall a\from P\ (m \perp l
\and a \out m \imp a \sim_{mP} \pi_l(a))$

\item{(iii)} $\forall P\ \forall m\liesin P\ \forall a,c\from P\ \forall
a^*\ (a^* = \pi_m(a) \and \seg ac \shorter \seg a{a^*} \imp a \sim_{mP} c)$

\indentedlayout{

\proof

(i)

Consider any plane $Q$, any line $l$, and any point $a$, such that $Q \perp l$
and $a \out Q$.

\ind Choose the plane $R$ such that $a \in R$ and $R \perp_{\pi_l(a)} l$.

\ind Since $a \out Q$ and $a \in R$ we have $Q \apart R$,

\ind so by theorem~4.60(ii) $Q \parallel R$,

\ind so since $a, \pi_l(a) \in R$ theorem~2.37(i) gives $a \sim_Q \pi_l(a)$.

This shows that $\forall Q\ \forall l\ \forall a\ (Q \perp l \and a \out Q \imp
a \sim_Q \pi_l(a))$.

\medbreak

(ii)

Consider any plane $P$, any lines $l,m\liesin P$, and any point $a\from P$, such
that $m \perp l$ and $a \out m$.

\ind Choose the point $b$ such that $m \perp_b l$.

\ind By theorem~4.50(ii) choose the plane $Q$ such that $Q \perp_b l$.

\ind By theorem~4.55(i) $m \liesin Q$,

\ind By theorem~4.49(i) $l \liesout Q$,

\ind so $P \apart Q$,

\ind so $P \meets_m Q$,

\ind so $a \out Q$,

\ind so by part~(i) $a \sim_Q \pi_l(a)$,

\ind so, since $a \in P$ and $\pi_l(a) \in l \liesin P$, theorem~2.16(ii) gives
$a \sim_{mP} \pi_l(a)$.

This shows that $\forall P\ \forall l,m\liesin P\ \forall a\from P\ (m \perp l
\and a \out m \imp a \sim_{mP} \pi_l(a))$.

\medbreak

(iii)

Consider any plane $P$, any line $m\liesin P$, and any points $a,c\from P$ and
point $a^*$, such that $a^* = \pi_m(a)$ and $\seg ac \shorter \seg a{a^*}$.

\ind By theorem~4.4(i) (positive line segments), $a \apart a^*$,

\ind so by theorem~4.70(ii) $a \out m$,

\ind and $a{a^*} \perp_{a^*} m$,

\ind so by theorem~4.48(i) $c \out m$.

\ind Consider any point $d$ such that $\B(a,d,c)$.

\iind By theorem~4.3(ii) $\seg ad \shorter \seg ac \shorter \seg a{a^*}$,

\iind so by theorem~4.48(i) $d \out m$.

\ind This shows that $\forall d\ (\B(a,d,c) \imp d \out m)$.

\ind Thus $a \sim_{mP} c$.

This shows that $\forall P\ \forall m\liesin P\ \forall a,c\from P\ \forall a^*\
(a^* = \pi_m(a) \and \seg ac \shorter \seg a{a^*} \imp a \sim_{mP} c)$. \qed }

\theorem 4.73.

\item{(i)} $\forall a,b,c,c_1,d\ (\B(d,a,b) \and \seg ab \cong \seg ac,\seg ad
\and c_1 = \pi_{ab}(c) \imp \seg a{c_1} \shortereq \seg ab \and \NOT\B(c_1,d,b)
\and \NOT\B(d,b,c_1) \and c_1 \in \seg db)$

\item{(ii)} $\forall a,b,c,c_1,a',b',c',c'_1\ (a \apart b \and
\seg ab \cong \seg ac,\seg{a'}{b'}, \seg{a'}{c'} \and c_1 = \pi_{ab}(c)
\and c'_1 = \pi_{a'b'}(c') \imp (\seg b{c_1}
\shorter \seg{b'}{c'_1} \iff \seg bc \shorter \seg{b'}{c'}))$

\indentedlayout{

\proof

(i)

Consider any points $a,b,c,c_1,d$ such that $\B(d,a,b)$ and $\seg ab \cong \seg
ac,\seg ad$ and $c_1 = \pi_{ab}(c)$.

\ind Choose the plane $Q$ such that $c \in Q$ and $Q \perp_{c_1} ab$.

\ind By theorem~4.51(i) $\seg a{c_1} \shortereq \seg ac \cong \seg ab$

\ind Suppose $\B(c_1,d,b)$.

\iind Then $\B_4(c_1,d,a,b)$, so $\B(c_1,a,b)$,

\iind so by theorem~4.3(ii) $\seg ab \shorter \seg a{c_1}$,

\iind contrary to $\seg a{c_1} \shortereq \seg ab$, just proved.

\ind This shows that $\NOT\B(c_1,d,b)$.

\ind Similarly $\NOT\B(d,b,c_1)$.

\ind But $c_1 \in ab = db$,

\ind so by theorem~2.40(x) $c_1 \in \seg db$.

This shows that $\forall a,b,c,c_1,d\ (\B(d,a,b) \and \seg ab \cong \seg ac,\seg
ad \and c_1 = \pi_{ab}(c) \imp \seg a{c_1} \shortereq \seg ab \and
\NOT\B(c_1,d,b) \and \NOT\B(d,b,c_1) \and c_1 \in \seg db)$.

\medbreak

(ii)

Consider any points $a,b,c,c_1,a',b',c',c'_1$ such that $a \apart b$ and $\seg
ab \cong \seg ac,\seg{a'}{b'}, \seg{a'}{c'}$ and $c_1 = \pi_{ab}(c)$ and $c'_1 =
\pi_{a'b'}(c')$.

\ind By axiom~4.2 choose a point $d$ such that $\B(d,a,b)$ and $\seg ab
\cong \seg ad$,

\ind and a point $d'$ such that $\B(d',a',b')$ and $\seg{a'}{b'}
\cong \seg{a'}{d'}$.

\ind Then $a \apart c,d$ and $a' \apart c',d'$.

\ind Note that all the following arguments are symmetric under a swapping of
$b$ and $d$ and swapping of primed and unprimed variables, i.e., $a,b,c,c_1,d
\leftrightarrow a',d',c',c'_1,b'$; I shall call this transformation
\ic{reversing variables} in this proof.

\ind Choose the planes $Q,Q'$ such that $c \in Q$ and $Q \perp_{c_1} ab$ and
$c' \in Q'$ and $Q' \perp_{c'_1} a'b'$.

\ind By part~(i), $\seg a{c_1} \shortereq \seg ab$ and $\NOT\B(c_1,d,b)$ and
$\NOT\B(d,b,c_1)$ and $c_1 \in \seg db$ and $\seg{a'}{c'_1} \shortereq
\seg{a'}{b'}$ and $\NOT\B(c'_1,d',b')$ and $\NOT\B(d',b',c'_1)$ and $c'_1 \in
\seg{d'}{b'}$.

\ind Also $\NOT\B(a,b,c_1)$, since $\B(a,b,c_1)$ would imply $\seg ab \shorter
\seg a{c_1}$, which is false.

\ind Similarly $\NOT\B(c_1,d,a)$ and $\NOT\B(a',b',c'_1)$ and
$\NOT\B(c'_1,d',a')$.

\ind Since $c_1 \in \seg db$ and $c'_1 \in \seg{d'}{b'}$ axiom~4.4 gives $\seg
b{c_1} \shorter \seg {b'}{c'_1} \iff \seg{d'}{c'_1} \shorter \seg d{c_1}$.~(1)

\ind An instance of axiom~4.7 is $\B(d,a,b) \and \B(d',a',b') \and
\seg{d'}{c'} \shorter \seg dc \imp \seg{d'}{a'} \incong \seg da \OR \seg{a'}{b'}
\incong \seg ab \OR \seg{a'}{c'} \shorter \seg ac \OR \seg{b'}{c'} \longer \seg
bc$,

\ind which simplifies to $\seg{d'}{c'} \shorter \seg dc \imp \seg{b'}{c'}
\longer \seg bc$.

\ind Similarly, reversing variables, we prove $\seg bc \shorter
\seg{b'}{c'} \imp \seg dc \longer \seg{d'}{c'}$.

\ind Thus $\seg bc \shorter \seg{b'}{c'} \iff \seg{d'}{c'} \shorter \seg
dc$.~(2)

\ind Define the mediator plane $P$ of $d$ and $b$, and the mediator plane $P'$
of $d'$ and $b'$.

\ind Thus $P \perp_a db$ and $P' \perp_{a'} d'b'$, so $P \meets_a db = ab$
and $P' \meets_{a'} d'b' = a'b'$.

\ind Suppose $\seg b{c_1} \shorter \seg{b'}{c'_1}$.

\iind By theorem~4.4(i) (positive line segments) $b' \apart c'_1$,

\iind so by theorem~4.71(i) $b' \apart c'$,

\iind so by theorem~4.4(v) $b \apart c \OR \seg bc \shorter \seg{b'}{c'}$.~(3)

\iind Since $\seg b{c_1} \shorter \seg{b'}{c'_1}$, (1) gives $\seg{d'}{c'_1}
\shorter \seg d{c_1}$,

\iind so by theorem~4.4(i) $d \apart c_1$,

\iind so by theorem~4.71(i) $d \apart c$,

\iind so by theorem~4.4(v) $d' \apart c' \OR \seg{d'}{c'} \shorter \seg dc$.~(4)

\iind From the hypothesis $\seg b{c_1} \shorter \seg{b'}{c'_1}$ (and since
$\seg ba \cong \seg{b'}{a'}$) we get $\seg b{c_1} \shorter \seg ba \OR
\seg{b'}{a'} \shorter \seg{b'}{c'_1}$.~(5)

\iind Suppose $b \apart c$ and $\seg b{c_1} \shorter \seg ba$.

\iiind Then by theorem~4.6(vii) $c_1 \sim_a b$,

\iiind so $c_1 \sim_{a,ab} b$,

\iiind so $c_1 \apart a$, so by theorem~4.70(iii) $c \out P$.

\iiind Then by theorem~4.72(i) and theorem~2.19(ii) $c \sim_P c_1 \sim_P b$,

\iiind so since $P$ is the mediator of $d$ and $b$ theorem~4.47(iv) gives
$\seg dc \longer \seg bc$,

\iiind which means that $\angle bac$ is acute,

\iiind so by theorem~4.37(vi) $\angle bac \smaller \angle{b'}{a'}{c'} \OR
\angle{b'}{a'}{c'} \acute$,

\iiind so by theorem~4.25(i) (side-angle-side) $\seg bc \shorter \seg{b'}{c'}
\OR \angle{b'}{a'}{c'} \acute$.

\iiind Suppose $\angle{b'}{a'}{c'} \acute$.

\iiiind Then $\seg{b'}{c'} \shorter \seg{d'}{c'}$,

\iiiind so $d' \apart c'$ and by theorem~4.47(iv) $c' \sim_{P'} b'$,

\iiiind so $c' \out P'$, so by theorem~4.72(i) $c'_1 \sim_{P'} c' \sim_{P'}
b'$,

\iiiind so by theorem~2.19(ii) $c'_1 \sim_{a',a'b'} b'$,

\iiiind so $c'_1 \sim_{a'} b'$.

\iiiind Since $\apart\!(c,d,b)$ axiom~4.3 gives $c \out db = ab$,

\iiiind so $c \apart c_1$.

\iiiind Since $\apart\!(c',d',b')$ axiom~4.3 gives $c' \out d'b' = a'b'$,

\iiiind so $c' \apart c'_1$.

\iiiind Since $Q \perp_{c_1} ab$ and $c \apart c_1$ theorem~4.51(ii) gives $\seg
a{c_1} \shorter \seg ac \cong \seg ab$,

\iiiind so $c_1 \apart b$.

\iiiind Since $\seg b{c_1} \shorter \seg{b'}{c'_1}$ we have $c'_1 \apart b'$.

\iiiind Since $c'_1 \sim_{a'} b'$ we have $\NOT\B(c'_1,a',b')$,

\iiiind so since $\NOT\B(a',b',c'_1)$ theorem~2.40(x) gives $c'_1 \in
\seg{a'}{b'}$,

\iiiind so since $\seg b{c_1} \shorter \seg{b'}{c'_1}$ axiom~4.4 gives $\seg
a{c_1} \longer \seg{a'}{c'_1}$.

\iiiind By theorem~4.49(iv) $c_1c \perp_{c_1} ab$ and $c'_1c' \perp_{c'_1}
a'b'$,

\iiiind so by theorem~4.48(v) $\seg{c_1}c \shorter \seg{c'_1}{c'}$,

\iiiind so by theorem~4.48(v) $\seg bc \shorter \seg{b'}{c'}$.

\iiind This shows that $\angle{b'}{a'}{c'} \acute \imp \seg bc \shorter
\seg{b'}{c'}$.

\iiind Hence in both cases $\seg bc \shorter \seg{b'}{c'}$.

\iind This shows that $b \apart c \and \seg b{c_1} \shorter \seg ba \imp \seg
bc \shorter \seg{b'}{c'}$.~(6)

\iind Similarly, reversing variables, we show $d' \apart c' \and
\seg{d'}{c'_1} \shorter \seg{d'}{a'} \imp \seg{d'}{c'} \shorter \seg dc$.~(7)

\iind From (3) and (6) we get $\seg b{c_1} \shorter \seg ba \imp \seg
bc \shorter \seg{b'}{c'}$.~(8)

\iind From (4) and (7) we get $\seg{d'}{c'_1} \shorter \seg{d'}{a'} \imp
\seg{d'}{c'} \shorter \seg dc$.

\iind Since $c'_1 \in \seg{d'}{b'}$ axiom~4.4 gives $\seg{b'}{a'} \shorter
\seg{b'}{c'_1} \imp \seg{d'}{c'_1} \shorter \seg{d'}{a'}$.

\iind Combining these last two with (2) gives
$\seg{b'}{a'} \shorter \seg{b'}{c'_1} \imp \seg bc \shorter \seg{b'}{c'}$,

\iind and combining this with (5) and (8) gives $\seg bc \shorter
\seg{b'}{c'}$.

\ind This shows that $\seg b{c_1} \shorter \seg{b'}{c'_1} \imp
\seg bc \shorter \seg{b'}{c'}$.

\ind Conversely suppose $\seg bc \shorter \seg{b'}{c'}$.

\iind By theorem~4.4(i) (positive line segments) $b' \apart c'$,

\iind so $b' \apart c'_1 \OR c'_1 \apart c'$.

\iind Suppose $c'_1 \apart c'$.

\iiind Then since $Q' \perp_{c'_1} a'b'$ theorem~4.51(ii) gives $\seg{a'}{c'_1}
\shorter \seg{a'}{c'} \cong \seg{a'}{b'}$,

\iiind so $c'_1 \apart b'$.

\iind This shows that $c'_1 \apart c' \imp c'_1 \apart b'$.

\iind Thus in both cases $b' \apart c'_1$,

\iind so by theorem~4.4(v) (positive line segments) $b \apart c_1 \OR \seg
b{c_1} \shorter \seg{b'}{c'_1}$.~(9)

\iind By (2), $\seg{d'}{c'} \shorter \seg dc$,

\iind so by theorem~4.4(i) $d \apart c$,

\iind so by theorem~4.4(v) $d \apart c_1 \OR c_1 \apart c$.

\iind Suppose $c_1 \apart c$.

\iiind Then since $Q \perp_{c_1} ab$ theorem~4.51(ii) gives $\seg a{c_1}
\shorter \seg ac \cong \seg ad$,

\iiind so $c_1 \apart d$.

\iind This shows that $c_1 \apart c \imp c_1 \apart d$.

\iind Thus in both cases $d \apart c_1$,

\iind so by theorem~4.4(v) (positive line segments) $d' \apart c'_1 \OR
\seg{d'}{c'_1} \shorter \seg d{c_1}$.~(10)

\iind From the hypothesis $\seg bc \shorter \seg{b'}{c'}$ theorem~4.25(i)
(side-angle-side) gives $\angle bac \smaller \angle{b'}{a'}{c'}$,

\iind so by theorem~4.37(viii) $\angle bac \acute \OR \angle{b'}{a'}{c'}
\obtuse$,

\iind i.e., $\seg bc \shorter \seg dc \OR \seg{d'}{c'} \shorter
\seg{b'}{c'}$.~(11)

\iind Suppose $b \apart c_1$ and $\seg bc \shorter \seg dc$.

\iiind Then by theorem~4.71(i) $b \apart c$,

\iiind and since $P$ is the mediator of $d$ and $b$ theorem~4.47(iv) gives
$b \sim_P c$,

\iiind so $c \out P$,

\iiind so by theorem~4.72(i) $b \sim_P c \sim_P c_1$,

\iiind so by theorem~4.47(iv) $\seg b{c_1} \shorter \seg d{c_1}$,

\iiind so $\seg b{c_1} \shorter \seg{b'}{c'_1} \OR \seg{b'}{c'_1} \shorter
\seg{d'}{c'_1} \OR \seg{d'}{c'_1} \shorter \seg d{c_1}$.

\iiind so, by (1) and theorem~4.47(iv) again, $\seg b{c_1} \shorter
\seg{b'}{c'_1} \OR b' \sim_{P'} c'_1$.

\iiind Suppose $b' \sim_{P'} c'_1$.

\iiiind Then $d' \apart c'_1$,

\iiiind so by theorem~4.71(i) $d' \apart c'$.

\iiiind Since $P \meets_a ab$ and $P' \meets_{a'} a'b'$ theorem~2.23(v) gives
$b \sim_a c_1$ and $b' \sim_{a'} c'_1$.

\iiiind Since $\apart\!(d,b,c)$ axiom~4.3 gives $c \out db = ab$,

\iiiind so $c \apart c_1$.

\iiiind Since $\apart\!(d',b',c')$ axiom~4.3 gives $c' \out d'b' = a'b'$,

\iiiind so $c' \apart c'_1$.

\iiiind Since $\seg bc \shorter \seg{b'}{c'}$ and $Q \perp_{c_1} ab$ and $Q'
\perp_{c'_1} a'b'$ theorem~4.51(vi) gives $\seg b{c_1} \shorter \seg{b'}{c'_1}
\OR \seg c{c_1} \shorter \seg{c'}{c'_1}$.

\iiiind Suppose $\seg c{c_1} \shorter \seg{c'}{c'_1}$.

\iiiiind By theorem~4.49(iv) $cc_1 \perp_{c_1} ab$ and $c'c'_1 \perp_{c'_1}
a'b'$,

\iiiiind so by theorem~4.48(v) $\seg ac \shorter \seg{a'}{c'} \OR \seg a{c_1}
\longer \seg{a'}{c'_1}$,

\iiiiind but $\seg ac \cong \seg{a'}{c'}$, so in fact $\seg a{c_1} \longer
\seg{a'}{c'_1}$.

\iiiiind Since $b \sim_a c_1$ we have $\NOT\B(c_1,a,b)$,

\iiiiind so together with $\NOT\B(a,b,c_1)$ this gives by theorem~2.40(x) $c_1
\in \seg ab$,

\iiiiind so by axiom~4.4 $\seg b{c_1} \shorter \seg{b'}{c'_1}$.

\iiiind This shows that $\seg c{c_1} \shorter \seg{c'}{c'_1} \imp
\seg b{c_1} \shorter \seg{b'}{c'_1}$.

\iiiind Thus in both cases $\seg b{c_1} \shorter \seg{b'}{c'_1}$.

\iiind This shows that $b' \sim_{P'} c'_1 \imp \seg b{c_1} \shorter
\seg{b'}{c'_1}$.

\iiind Thus in both cases $\seg b{c_1} \shorter \seg{b'}{c'_1}$.

\iind This shows that $b \apart c_1 \and \seg bc \shorter \seg dc \imp
\seg b{c_1} \shorter \seg{b'}{c'_1}$.~(12)

\iind Similarly, reversing variables, we show $d' \apart c'_1 \and \seg{d'}{c'}
\shorter \seg{b'}{c'} \imp \seg{d'}{c'_1} \shorter \seg d{c_1}$.~(13)

\iind From (9) and (12) we get $\seg bc \shorter \seg dc \imp
\seg b{c_1} \shorter \seg{b'}{c'_1}$.~(14)

\iind From (10) and (13) we get $\seg{d'}{c'} \shorter \seg{b'}{c'} \imp
\seg{d'}{c'_1} \shorter \seg d{c_1}$,

\iind and applying (1) to this gives $\seg{d'}{c'} \shorter \seg{b'}{c'} \imp
\seg b{c_1} \shorter \seg{b'}{c'_1}$,

\iind and combining this with (11) and (14) gives $\seg b{c_1} \shorter
\seg{b'}{c'_1}$.

\ind This shows that $\seg bc \shorter \seg{b'}{c'} \imp \seg b{c_1} \shorter
\seg{b'}{c'_1}$.

This shows that $\forall a,b,c,c_1,a',b',c',c'_1\ (a \apart b \and \seg ab \cong
\seg ac,\seg{a'}{b'}, \seg{a'}{c'} \and c_1 = \pi_{ab}(c) \and c'_1 =
\pi_{a'b'}(c') \imp (\seg b{c_1} \shorter \seg{b'}{c'_1} \iff \seg bc \shorter
\seg{b'}{c'}))$. \qed }

\defn The \i{height} of a point $a$ above a line $l$, $\height(a,l)$, is the
line segment $\seg a{a^*}$, where $a^* = \pi_l(a)$.

\theorem 4.74.

\item{(i)} For any point $a$ and line $l$, the line segment $\height(a,l)$ is
positive iff $a \out l$.

\item{(ii)} $\forall^\# a,b,c\ \forall^\# d,e,f\ (\triangle abc \cong \triangle
def \imp \height(c,ab) \cong \height(f,de))$

\indentedlayout{

\proof

(i) is just theorem~4.70(ii).

\medbreak

(ii)

Consider any separate points $a,b,c$ and any separate points $d,e,f$ such that
$\triangle abc \cong \triangle def$.

\ind Define points $c^* \equiv \pi_{ab}(c)$ and $f^* \equiv \pi_{de}(f)$.

\ind Suppose $\seg c{c^*} \incong \seg f{f^*}$.

\iind Then $\seg f{f^*} \shorter \seg c{c^*} \OR \seg c{c^*} \shorter \seg
f{f^*}$,

\iind so by theorem~4.4(i) $c \apart c^* \OR f \apart f^*$.

\iind Suppose $c \apart c^*$.

\iiind By theorem~4.70(ii) $c \out ab$,

\iiind so by theorem~4.16 $f \out de$,

\iiind so $f \apart f^*$.

\iind This shows that $c \apart c^* \imp f \apart f^*$.

\iind Similarly $f \apart f^* \imp c \apart c^*$.

\iind Thus $c \apart c^*$ and $f \apart f^*$.

\iind Since $a \apart b$ we have $a \apart c^* \OR c^* \apart b$.

\iind Suppose $a \apart c^*$.

\iiind Then $b \sim_a c^* \OR \B(b,a,c^*)$.

\iiind Suppose $b \sim_a c^*$.

\iiiind Then by theorem~4.62(i) $\angle bac$ is acute,

\iiiind but $\angle bac \cong \angle edf$, so $\angle edf$ is also acute,

\iiiind so by theorem~4.62(i) $e \sim_d f^*$.

\iiiind By theorem~2.62(iv) $\angle {c^*}ac = \angle bac \cong \angle edf \cong
\angle{f^*}df$.

\iiind This shows that $b \sim_a c^* \imp d \apart f^* \and \angle {c^*}ac \cong
\angle{f^*}df$.

\iiind Suppose $\B(b,a,c^*)$.

\iiiind Then by theorem~4.62(ii) $\angle bac$ is obtuse,

\iiiind but $\angle bac \cong \angle edf$, so $\angle edf$ is also obtuse,

\iiiind so by theorem~4.62(ii) $\B(e,d,f^*)$.

\iiiind Since $\angle bac \cong \angle edf$, theorem~4.31(ii) (supplementary
angles) gives $\angle{c^*}ac \cong \angle{f^*}df$.

\iiind This shows that $\B(b,a,c^*) \imp d \apart f^* \and \angle{c^*}ac \cong
\angle{f^*}df$.

\iiind Thus in both cases $ d \apart f^* \and \angle{c^*}ac \cong
\angle{f^*}df$.

\iiind We also know that $\angle c{c^*}a$ and $\angle f{f^*}d$ are both right,

\iiind and $\seg ac \cong \seg df$, and $c \out ab = ac^*$, i.e., $c,a,c^*$ are
contralinear.

\iiind Hence by theorem~4.34(v) (angle-side-angle) $\triangle c{c^*}a \cong
\triangle f{f^*}d$,

\iiind so $\seg c{c^*} \cong \seg f{f^*}$.

\iind This shows that $a \apart c^* \imp \seg c{c^*} \cong \seg f{f^*}$.

\iind Similarly $c^* \apart b \imp \seg c{c^*} \cong \seg f{f^*}$.

\iind Thus in both cases $\seg c{c^*} \cong \seg f{f^*}$.

\iind But this is contrary to hypothesis.

\ind This refutes $\seg c{c^*} \incong \seg f{f^*}$,

\ind and so shows that $\seg c{c^*} \cong \seg f{f^*}$,

\ind i.e., $\height(c,ab) \cong \height(f,de)$.

This shows that $\forall^\# a,b,c\ \forall^\# d,e,f\ (\triangle abc \cong
\triangle def \imp \height(c,ab) \cong \height(f,de))$. \qed }

\defn For any plane $P$ and any point $a$, the \i{orthogonal projection} of $a$
onto $P$, $\pi_P(a)$, is defined as follows. By theorem~4.63 there is a unique
line $l$ such that $a \in l$ and $P \perp l$. By theorem~4.49(iii) there is a
unique point $b$ such that $P \perp_b l$. Define $\pi_P(a) \equiv b$.

\theorem 4.75.

\item{(i)} $\forall P\ \forall a\from P\ \pi_P(a)=a$

\item{(ii)} $\forall P\ \forall a\ (a \apart \pi_P(a) \iff a \out P)$

\item{(iii)} $\forall P\ \forall l\ \forall a\ (a \in l \and P \perp l \imp
\forall b\ (b \out l \iff \pi_P(b) \apart \pi_P(a)))$

\item{(iv)} $\forall P\ \forall l\liesin P\ \forall a\ \forall b\from l\
(\pi_P(a) = b \imp \pi_l(a) = b)$

\item{(v)} $\forall P\ \forall a,b\ (\pi_P(a) \apart \pi_P(b) \imp a \apart b)$

\item{(vi)} $\forall P\ \forall l\ (P \perp l \iff \NOT\,\exists a,b\from l\
\pi_P(a) \apart \pi_P(b) \iff \NOT\,\exists a,b\from P\ \pi_l(a) \apart
\pi_l(b))$

\medskip\f
(Note that part~(vi) shows that $P \perp l$ is a negative statement, and hence
can be proved using the excluded middle, as in theorem~0.1.)

\indentedlayout{

\proof

(i)

Consider any line $P$ and any point $a\from P$.

\ind By theorem~4.53 choose the line $l$ such that $P \perp_a l$.

\ind By theorem~4.63 this is the unique line such that $a \in l$ and $P \perp
l$.

\ind So by definition $\pi_P(a)=a$.

This shows that $\forall P\ \forall a\from P\ \pi_p(a)=a$.

\medbreak

(ii)

Consider any line $P$ and any point $a$.

\ind Choose the line $l$ such that $a \in l$ and $P \perp_{\pi_P(a)} l$.

\ind By theorem~4.49(ii) $P \meets_{\pi_P(a)} l$,

\ind so $a \apart \pi_P(a) \iff a \out P;l \iff a \out P$.

This shows that $\forall P\ \forall a\ (a \apart \pi_P(a) \iff a \out P)$.

\medbreak

(iii)

Consider any plane $P$, any line $l$, and any point $a$, such that $a \in l$ and
$P \perp l$.

\ind Thus $P \perp_{\pi_P(a)} l$.

\ind Consider any point $b$.

\iind Choose the line $m$ such that $b \in m$ and $P \perp_{\pi_P(b)} m$.

\iind Suppose $b \out l$.

\iiind Then $m \apart l$,

\iiind so by theorem~4.49(v) $\pi_P(b) \apart \pi_P(a)$.

\iind This shows that $b \out l \imp \pi_P(b) \apart \pi_P(a)$.

\iind Suppose $\pi_P(b) \apart \pi_P(a)$.

\iiind By theorem~4.49(v) $m \apart l$,

\iiind so by theorem~4.59(ii) $m \parallel l$,

\iiind so $b \out l$.

\iind This shows that $\pi_P(b) \apart \pi_P(a) \imp b \out l$.

\ind This shows that $\forall b\ (b \out l \iff \pi_P(b) \apart \pi_P(a))$.

This shows that $\forall P\ \forall l\ \forall a\ (a \in l \and P \perp l \imp
\forall b\ (b \out l \iff \pi_P(b) \apart \pi_P(a)))$.

(iv)

Consider any plane $P$, any line $l\liesin P$, and any points $a$ and $b\from
l$, such that $\pi_P(a) = b$.

\ind Choose the line $m$ such that $a \in m$ and $P \perp_b m$.

\ind Choose the plane $Q$ such that $a \in Q$ and $Q \perp_{\pi_l(a)} l$.

\ind Since $l \liesin P$ and $Q \perp l$ we have $P \perp Q$,

\ind so by theorem~4.57(vi) $m \liesin Q$.

\ind Choose the point $b' \equiv \pi_l(a)$.

\ind Thus $Q \perp_{b'} l$, so by theorem~4.49(ii) $Q \meets_{b'} l$,

\ind but since $b \in m \liesin Q$ and $b \in l$ this gives $b = b'$,

\ind so $\pi_l(a) = b$.

This shows that $\forall P\ \forall l\liesin P\ \forall a\ \forall b\from l\
(\pi_P(a) = b \imp \pi_l(a) = b)$.

\medbreak

(v)

Consider any plane $P$ and any points $a,b$ such that $\pi_P(a) \apart
\pi_P(b)$.

\ind By theorem~4.63 choose the line $l$ such that $a \in l$ and $P \perp l$.

\ind By part~(iii) $b \out l$,

\ind so $a \apart b$.

This shows that $\forall P\ \forall a,b\ (\pi_P(a) \apart \pi_P(b) \imp a \apart
b)$.

\medbreak

(vi)

Consider any plane $P$ and line $l$.

\ind Suppose $P \perp l$.

\iind Choose the point $c$ such that $P \perp_c l$.

\iind Consider any points $a,b \from l$.

\iiind Then $l$ is the line such that $a \in l$ and $P \perp l$, and is also
the line such that $b \in l$ and $P \perp l$,

\iiind so $\pi_P(a) = c = \pi_P(b)$.

\iind This shows that $\forall a,b\from l\ \pi_P(a) = \pi_P(b)$,

\iind i.e., $\NOT\, \exists a,b\from l\ \pi_P(a) \apart \pi_P(b)$.

\ind This shows that $P \perp l \imp \NOT\, \exists a,b\from l\ \pi_P(a) \apart
\pi_P(b)$.

\ind Conversely suppose $\NOT\, \exists a,b\from l\ \pi_P(a) \apart \pi_P(b)$.

\iind Thus $\forall a,b\from l\ \pi_P(a) = \pi_P(b)$.

\iind Choose a point $a \from l$.

\iind Choose the line $m$ such that $a \in m$ and $P \perp_c m$, where $c
\equiv \pi_P(a)$.

\iind Consider any point $b \from l$.

\iiind Choose the line $m'$ such that $b \in m'$ and $P \perp_{\pi_P(b)} m'$.

\iiind Then $\pi_P(b) = \pi_P(a) = c$.

\iiind Thus $P \perp_c m$ and $P \perp_c m'$, so by theorem~4.53 $m = m'$,

\iiind so $b \in m$.

\iind This shows that $\forall b\from l\ b \in m$.

\iind Hence by theorem~1.1(ii) $l=m$,

\iind so $P \perp l$.

\ind This shows that $\NOT\, \exists a,b\from l\ \pi_P(a) \apart \pi_P(b) \imp
P \perp l$.

\ind Suppose $P \perp l$.

\iind Choose the point $c$ such that $P \perp_c l$.

\iind Consider any points $a,b \from P$.

\iiind Then $P$ is the plane such that $a \in P$ and $P \perp l$, and is also
the plane such that $b \in P$ and $P \perp l$,

\iiind so $\pi_l(a) = c = \pi_l(b)$.

\iind This shows that $\forall a,b\from P\ \pi_l(a) = \pi_l(b)$,

\iind i.e., $\NOT\, \exists a,b\from P\ \pi_l(a) \apart \pi_l(b)$.

\ind This shows that $P \perp l \imp \NOT\, \exists a,b\from P\ \pi_l(a) \apart
\pi_l(b)$.

\ind Conversely suppose $\NOT\, \exists a,b\from P\ \pi_l(a) \apart \pi_l(b)$.

\iind Thus $\forall a,b\from P\ \pi_l(a) = \pi_l(b)$.

\iind Choose a point $a \from P$.

\iind Choose the plane $Q$ such that $a \in Q$ and $Q \perp_c l$, where $c
\equiv \pi_l(a)$.

\iind Consider any point $b \from P$.

\iiind Choose the plane $Q'$ such that $b \in Q'$ and $Q' \perp_{\pi_l(b)}
l$.

\iiind Then $\pi_P(b) = \pi_P(a) = c$.

\iiind Thus $Q \perp_c l$ and $Q' \perp_c l$, so by theorem~4.50(ii) $Q = Q'$,

\iiind so $b \in Q$.

\iind This shows that $\forall b\from P\ b \in Q$.

\iind Hence by theorem~1.1(iv) $P=Q$,

\iind so $P \perp l$.

\ind This shows that $\NOT\, \exists a,b\from P\ \pi_l(a) \apart \pi_l(b) \imp
P \perp l$.

This shows that $\forall P\ \forall l\ (P \perp l \iff \NOT\, \exists a,b\from
l\ \pi_P(a) \apart \pi_P(b) \iff \NOT\, \exists a,b\from P\ \pi_l(a) \apart
\pi_l(b))$. \qed }

\theorem 4.76.

\item{(i)} $\forall P,Q\ \forall a,b\ (P \parallel Q \and b \in Q \and a
\simapart_P b \imp \forall c\ (a \simapart_Q c \imp a \simapart_P c))$

\item{(ii)} $\forall P,Q\ \forall a,b\ (P \parallel Q \and b \in Q \and a
\simapart_P b \imp \forall c\ (a \sim_P c \imp a \sim_Q c))$

\item{(iii)} $\forall a,b,c,d,e,f\ (\T(a,b,c,d) \and \seg ae \shorter \seg be
\imp \seg ce \shorter \seg de \OR \seg af \shorter \seg bf \OR \seg cf \longer
\seg df)$

\item{(iv)} $\forall l\ \forall a,b\from l\ \forall^\# c,d\from l\ \forall
e,f\ (\seg ae \shorter \seg be \imp \seg ce \incong \seg de \OR \seg af \shorter
\seg bf \OR \seg cf \incong \seg df)$

\item{(v)} $\forall l\ \forall a,b\from l\ \forall^\# c,d\from l\
\forall e,f\ (\seg ae \shorter \seg be \and \seg ce \cong \seg de \and \seg cf
\cong \seg df \imp \seg af \shorter \seg bf)$

\item{(vi)} $\forall a,b,c,d\ (\B(a,b,c) \imp \seg bd \shorter \seg ad; \seg
cd)$

\item{(vii)} $\forall l\ \forall a,b,c\from l\ \forall d\ (a \apart c \and
\NOT\B(b,a,c) \and \NOT\B(a,c,b) \imp \seg bd \shortereq \seg ad;\seg cd)$

\indentedlayout{

\proof

(i)

Consider any planes $P,Q$ and any points $a,b$ such that $P \parallel Q$ and $b
\in Q$ and $a \simapart_P b$.

\ind Consider any point $c$ such that $a \simapart_Q c$.

\iind Choose a point $d\from Q$ such that $\B(a,d,c)$.

\iind By theorem~2.37(i) $d \sim_P b \simapart_P a$,

\iind so choose a point $e\from P$ such that $\B(a,e,d)$.

\iind Then $\B_4(a,e,d,c)$, so $\B(a,e,c)$.

\iind Now, $a \out P$,

\iind so $ac \liesout P$,

\iind so $ac \meets_e P$,

\iind so $c \out P$.

\iind Thus $a \simapart_P c$.

\ind This shows that $\forall c\ (a \simapart_Q c \imp a \simapart_P c)$.

This shows that $\forall P,Q\ \forall a,b\ (P \parallel Q \and b \in Q \and a
\simapart_P b \imp \forall c\ (a \simapart_Q c \imp a \simapart_P c))$.

\medbreak

(ii)

Consider any planes $P,Q$ and any point $a,b$ such that $P \parallel Q$ and $b
\in Q$ and $a \simapart_P b$.

\ind Consider any point $c$ such that $a \sim_P c$.

\iind Then $c \sim_P a \simapart_P b$,

\iind so choose a point $d \from P$ such that $\B(c,d,b)$.

\iind Since $P \parallel Q$ we have $d \out Q$,

\iind but $d \in bc$, so $bc \liesout Q$,

\iind so $b;c \out Q$,

\iind but $b \in Q$, so $c \out Q$.

\iind Choose a point $e \from P$ such that $\B(a,e,b)$.

\iind Since $P \parallel Q$ we have $e \out Q$,

\iind but $e \in ab$, so $ab \liesout Q$,

\iind so $a;b \out Q$,

\iind but $b \in Q$, so $a \out Q$,

\iind so
$$\eqqalign\quad{
a &\sim_Q e &\text{by theorem~2.14(vii), since $\B(a,e,b)$ and $e \out Q$}\cr
&\sim_Q d &\text{by theorem~2.37(i), since $e,d \in P$ and $P \parallel Q$}\cr
&\sim_Q c &\text{by theorem~2.14(vii), since $\B(c,d,b)$ and $d \out Q$.}\cr
}$$

\ind This shows that $\forall c\ (a \sim_P c \imp a \sim_Q c)$.

This shows that $\forall P,Q\ \forall a,b\ (P \parallel Q \and b \in Q \and a
\simapart_P b \imp \forall c\ (a \sim_P c \imp a \sim_Q c))$.

\medbreak

(iii)

Consider any points $a,b,c,d,e,f$ such that $\T(a,b,c,d)$ and $\seg ae \shorter
\seg be$.

\ind By theorem~2.27(i) $a \apart b$ and $c \apart d$; choose the line $l \equiv
ab = cd$.

\ind Choose points $g,h$ such that $\B(g,a,b)$ and $\B(a,b,h)$ and $\B(g,c,d)$
and $\B(c,d,h)$.

\ind By theorem~4.38 choose the midpoint $i$ of $a$ and $b$, and the midpoint
$j$ of $c$ and $d$,

\ind giving $\B(a,i,b)$ and $\seg ai \cong \seg bi$ and $\B(c,j,d)$ and $\seg
cj \cong \seg dj$.

\ind By theorem~4.47(i) choose the mediator plane $P$ of $a$ and $b$,
and the mediator plane $Q$ of $c$ and $d$.

\ind By theorem~4.50(i) $P \perp_i l$ and $Q \perp_j l$.

\ind By theorem~4.3(ii) $\seg ag \shorter \seg bg$ and $\seg ah \longer \seg
bh$ and $\seg cg \shorter \seg dg$ and $\seg ch \longer \seg dh$,

\ind so by theorem~4.47(ii,iii,iv) $g,e \sim_P a \simapart_P b \sim_P h$ and
$g \sim_Q c \simapart_Q d \sim_Q h$.

\ind Hence $e \out P$,

\ind so $e \out Q \OR Q \apart P$,

\ind so by theorem~4.60(ii) $e \out Q \OR Q \parallel P$,

\ind so $e \out Q \OR j \out P$,

\ind so $e \simapart_Q c \OR e \sim_Q c \OR j \simapart_P h \OR j \simapart_P
g$.~(1)

\ind Suppose $e \simapart_Q c$.

\iind Then $e \simapart_Q c \sim_Q g$,

\iind so since $e \sim_P g$ theorem~2.15(iv) gives $P \apart Q$,

\iind so by theorem~4.60(ii) $P \parallel Q$.

\iind Choose a point $k\from Q$ such that $\B(e,k,g)$.

\iind By theorem~2.14(vi) $k \sim_P e,g$.

\iind Since $j,k \in Q$ theorem~2.37(i) gives $j \sim_P k$.

\iind Hence $j \sim_P k \sim_P g \simapart_P h$.

\ind This shows that $e \simapart_Q c \imp j \simapart_P h$.~(2)

\ind Suppose $j \simapart_P g$.

\iind Since $j \in Q$ and $e \sim_P g$, part~(ii) gives $e \sim_Q g$,

\iind so $e \sim_Q g \sim_Q c$.

\ind This shows that $j \simapart_P g \imp e \sim_Q c$.~(3)

\ind Suppose $j \simapart_P h$.

\iind Since $j \out P$ but $j \in Q$ we have $P \apart Q$,

\iind so by theorem~4.60(ii) $P \parallel Q$,

\iind so $f \out P \OR f \out Q$,

\iind so $f \sim_P h \OR f \simapart_P h \OR f \sim_Q h \OR f \simapart_Q h$.

\iind Part~(i) gives $f \simapart_Q h \imp f \simapart_P h$.

\iind Part~(ii) gives $f \sim_P h \imp f \sim_Q h$.

\iind Thus $f \simapart_P h \OR f \sim_Q h$,

\iind so $f \sim_P a \OR f \sim_Q d$,

\iind so by theorem~4.47(iii,iv) $\seg af \shorter \seg bf \OR \seg cf \longer
\seg df$.

\ind This shows that $j \simapart_P h \imp \seg af \shorter \seg bf \OR \seg cf
\longer \seg df$.~(4)

\ind Also, by theorem~4.47(iii) $e \sim_Q c \imp \seg ce \shorter \seg de$.~(5)

\ind By (1), (2), (3), (4) and (5), $\seg ce \shorter \seg de \OR \seg af
\shorter \seg bf \OR \seg cf \longer \seg df$.

This shows that $\forall a,b,c,d,e,f\ (\T(a,b,c,d) \and \seg ae \shorter \seg be
\imp \seg ce \shorter \seg de \OR \seg af \shorter \seg bf \OR \seg cf \longer
\seg df)$.

\medbreak

(iv)

Consider any line $l$, any points $a,b,c,d\from l$ such that $c \apart d$, and
any points $e,f$, such that $\seg ae \shorter \seg be$.

\ind Since $\seg ae \shorter \seg be$ theorem~4.2(ii) gives $a \apart b$.

\ind By theorem~2.27(vi) $\T(a,b,c,d) \OR \T(b,a,c,d)$,

\ind so by theorem~2.27(ii) $\T(a,b,c,d) \OR \T(a,b,d,c)$.

\ind By part~(iii) $\T(a,b,c,d) \imp \seg ce \shorter \seg de \OR \seg af
\shorter \seg bf \OR \seg cf \longer \seg df$

\ind and $\T(a,b,d,c) \imp \seg de \shorter \seg ce \OR \seg af \shorter \seg
bf \OR \seg df \longer \seg cf$.

\ind Hence $\seg ce \incong \seg de \OR \seg af \shorter \seg bf \OR \seg cf
\incong \seg df$.

This shows that $\forall l\ \forall a,b\from l\ \forall^\# c,d\from l\ \forall
e,f\ (\seg ae \shorter \seg be \imp \seg ce \incong \seg de \OR \seg af \shorter
\seg bf \OR \seg cf \incong \seg df)$.

\medbreak

(v) follows immediately from (iv).

\medbreak

(vi)

Consider any points $a,b,c,d$ such that $\B(a,b,c)$.

\ind By axiom~4.3 $\seg bd \incong \seg ad;\seg cd \OR b \out ac$,

\ind but $b \in ac$, so $\seg bd \incong \seg ad;\seg cd$,

\ind so $\seg ad \shorter \seg bd \OR \seg bd \shorter \seg ad \OR
\seg bd \shorter \seg cd \OR \seg cd \shorter \seg bd$.

\ind By theorem~2.27(viii) $\T(a,b,b,c)$,

\ind so by part~(iii) $\seg ad \shorter \seg bd \imp \seg bd \shorter \seg cd
\OR \seg ab \shorter \seg bb \OR \seg bb \longer \seg cb$,

\ind by theorem~4.4(ii) rules out $\seg ab \shorter \seg bb$ and $\seg bb
\longer \seg cb$,

\ind so in fact $\seg ad \shorter \seg bd \imp \seg bd \shorter \seg cd$.

\ind Similarly $\seg cd \shorter \seg bd \imp \seg bd \shorter \seg ad$.

\ind Thus the four cases reduce to
$\seg bd \shorter \seg ad \OR \seg bd \shorter \seg cd$.

This shows that $\forall a,b,c,d\ (\B(a,b,c) \imp \seg bd \shorter \seg ad; \seg
cd)$.

\medbreak

(vii)

First we prove it under the additional hypothesis that $d \in l$.

Consider any line $l$ and any points $a,b,c,d\from l$ such that $a \apart c$ and
$\NOT\B(b,a,c)$ and $\NOT\B(a,c,b)$.

\ind By theorem~4.3(i) $\seg ad \incong \seg cd \OR \B(a,d,c)$,

\ind so $\seg ad \shorter \seg cd \OR \seg cd \shorter \seg ad \OR \B(a,d,c)$.

\ind Suppose $\seg ad \shorter \seg cd$ and $\seg cd \shorter \seg bd$.

\iind By theorem~4.2(ii) $c \apart b$,

\iind so $a \sim_{cl} b \OR a \simapart_{cl} b$;

\iind but we know $\NOT\B(a,c,b)$, so $a \sim_{cl} b$, i.e., $a \sim_c b$.

\iind By theorem~4.4(i) (positive line segments) $c,b \apart d$,

\iind so $b \sim_{dl} c \OR b \simapart_{dl} c$.

\iind Suppose $b \sim_{dl} c$.

\iiind Since $\seg ad \shorter \seg cd$ theorem~4.6(vii) gives $a \sim_c d$.

\iiind Since $\seg cd \shorter \seg bd$ theorem~4.3(v) gives $\B(d,c,b)$.

\iiind Thus $a \sim_{cl} d \simapart_{cl} b$,

\iiind i.e., $\B(a,c,b)$, contrary to hypothesis.

\iind This rules out $b \sim_{dl} c$.

\iind Suppose $b \simapart_{dl} c$.

\iiind Thus $\B(b,d,c)$.

\iiind Since $\seg ad \shorter \seg cd \shorter \seg bd$ theorem~4.2(ii)
gives $\apart\!(a,c,b)$,

\iiind so by axiom~2.6 $\B(a,c,b) \OR \B(b,a,c) \OR \B(a,b,c)$,

\iiind but two of these are excluded, so $\B(a,b,c)$,

\iiind so $\B_4(a,b,d,c)$, so $\B(a,b,d)$,

\iiind so by theorem~4.3(ii) $\seg bd \shorter \seg ad$,

\iiind contrary to hypothesis.

\iind This rules out $b \simapart_{dl} c$.

\iind This is a contradiction.

\ind This shows that $\seg ad \shorter \seg cd \imp \seg bd \shortereq \seg cd$.

\ind Similarly $\seg cd \shorter \seg ad \imp \seg bd \shortereq \seg ad$.

\ind Suppose $\B(a,d,c)$.

\iind Since $a,c \apart d$ we have $a \apart b \OR b \apart d$ and $c \apart b
\OR b \apart d$,

\iind so $a,c \apart b \OR b \apart d$.

\iind Suppose $a,c \apart b$.

\iiind Thus $\apart\!(a,c,b)$,

\iiind so by axiom~2.6 we must have $\B(a,b,c)$,

\iiind so by part~(vi) $\seg bd \shorter \seg ad; \seg cd$.

\iind This shows that $a,c \apart b \imp \seg bd \shorter \seg ad; \seg cd$.

\iind Suppose $b \apart d$.

\iiind By theorem~2.1(v) $\B(a,d,b) \OR \B(b,d,c)$.

\iiind Suppose $\B(a,d,b)$.

\iiiind Then $c \sim_d b$.

\iiiind Suppose $\seg bd \longer \seg cd$.

\iiiiind Then by theorem~4.3(v) $\B(d,c,b)$,

\iiiiind so $\B_4(a,d,c,b)$, so $\B(a,c,b)$,

\iiiiind contrary to hypothesis.

\iiiind This shows that $\seg bd \shortereq \seg cd$.

\iiind This shows that $\B(a,d,b) \imp \seg bd \shortereq \seg cd$.

\iiind Similarly $\B(b,d,c) \imp \seg bd \shortereq \seg ad$.

\iiind Thus $\seg bd \shortereq \seg ad; \seg cd$.

\iind This shows that $b \apart d \imp \seg bd \shortereq \seg ad; \seg cd$.

\iind Thus in either case $\seg bd \shortereq \seg ad; \seg cd$.

\ind This shows that $\B(a,d,c) \imp \seg bd \shortereq \seg ad; \seg cd$.

\ind Thus in all three cases $\seg bd \shortereq \seg ad; \seg cd$.

This shows that $\forall l\ \forall a,b,c,d\from l\ (a \apart c \and
\NOT\B(b,a,c) \and \NOT\B(a,c,b) \imp \seg bd \shortereq \seg ad;\seg
cd)$.~$(*)$

Now we prove the general case.

Consider any line $l$, any points $a,b,c\from l$, and any point $d$, such that
$a \apart c$ and $\NOT\B(b,a,c)$ and $\NOT\B(a,c,b)$.

\ind By theorem~4.64(i) construct the plane $P$ such that $d \in P$ and $P \perp
l$.

\ind Thus $P \perp_{d^*} l$, where $d^*$ is the projection $d^*$ of $d$ onto
$l$.

\ind By the special case $(*)$, $\seg b{d^*} \shortereq \seg a{d^*};\seg
c{d^*}$,

\ind so by theorem~4.51(vi) $\seg bd \shortereq \seg ad;\seg cd$.

This shows that $\forall l\ \forall a,b,c\from l\ \forall d\ (a \apart c \and
\NOT\B(b,a,c) \and \NOT\B(a,c,b) \imp \seg bd \shortereq \seg ad;\seg cd)$. \qed
}

\subhead{4.5. Orthogonal and orthonormal coordinate frames}
We have already defined coordinate frames in \S3.8. Now we shall redefine them,
using the concept of perpendicularity instead of the parallel axioms. The two
treatments will be brought together in \S5.4.

\defn An \i{orthogonal coordinate frame} is a quadruple of points
$(a,b_1,b_2,b_3)$ such that

\item{(a)} $a \apart b_1,b_2,b_3$,

\item{(b)} $ab_1 \perp_a ab_2$ and $ab_1 \perp_a ab_3$ and $ab_2 \perp_a ab_3$.

\defn An \i{orthonormal coordinate frame} is an orthogonal coordinate frame
$(a,b_1,\allowbreak b_2,\allowbreak b_3)$ such that

\item{(c)} $\seg a{b_1} \cong \seg a{b_3} \cong \seg a{b_3}$.

\medskip\f
In any orthogonal coordinate frame $(a,b_1,b_2,b_3)$, the \i{coordinate axes}
are the lines $ab_1$, $ab_2$, $ab_3$, and the \i{coordinate planes} are
$ab_2b_3$, $ab_1b_3$, $ab_1b_2$ (note that $a,b_2,b_3$ are contralinear by
theorem~4.41(ii), as are $a,b_1,b_3$ and $a,b_1,b_2$).

\theorem 4.77.

\item{(i)} There exists an orthonormal coordinate frame.

\item{(ii)} For any orthogonal coordinate frame $(a,b_1,b_2,b_3)$, with
coordinate axes $l_1,l_2,l_3$ and coordinate planes $P_1,P_2,P_3$, the points
$a,b_1,b_2,b_3$ are contraplanar, and $P_1 \perp_a l_1$ and $P_2 \perp_a l_2$
and $P_3 \perp_a l_3$ and $P_1 \perp_{l_3} P_2$ and $P_1 \perp_{l_2} P_3$ and
$P_2 \perp_{l_1} P_3$.

\indentedlayout{

\proof

(i)

Choose points $a,b_1$ such that $a \apart b_1$.

Choose a line $l_1 \equiv ab_1$.

By theorem~4.45 choose a line $l_2$ such that $l_1 \perp_a l_2$.

By theorem~1.4(i) choose a point $b_2^*\from l_2$ such that $a \apart b_2^*$.

By axiom~4.2 choose a point $b_2$ such that $\B(b_2^*,a,b_2)$ and $\seg a{b_1}
\cong \seg a{b_2}$.

Then $b_2 \in b_2^*a = l_2$,

and by theorem~4.41(ii) $l_1 \meets_a l_2$,

so $b_2 \out l_1$,

i.e., $a,b_1,b_2$ are contralinear.

By theorem~4.53 choose the line $l_3$ such that $ab_1b_2 \perp_a l_3$.

By theorem~1.4(i) choose a point $b_3^*\from l_3$ such that $a \apart b_3^*$.

By axiom~4.2 choose a point $b_3$ such that $\B(b_3^*,a,b_3)$ and $\seg a{b_1}
\cong \seg a{b_3}$.

Then $b_3 \in b_3^*a = l_3$,

and, since $ab_1b_2 \perp_a l_3$, we have $l_1 \perp_a l_3$ and $l_2 \perp_a
l_3$.

Thus $(a,b_1,b_2,b_3)$ is an orthonormal coordinate frame.

\medbreak\f

(ii)

Consider any orthogonal coordinate frame $(a,b_1,b_2,b_3)$, with coordinate axes
$l_1,l_2,l_3$ and coordinate planes $P_1,P_2,P_3$.

\ind It is immediate that $l_1 \liesin P_2,P_3$ and $l_2 \liesin P_1,P_3$ and
$l_3 \liesin P_1,P_2$.

\ind By theorem~4.41(i), $\apart\!(l_1,l_2,l_3)$.

\ind Since $l_2 \apart l_3$ and $l_2,l_3 \liesin P_1$ and $l_2,l_3 \perp_a
l_1$, theorem~4.55(ii) gives $P_1 \perp_a l_1$.

\ind Similarly $P_2 \perp_a l_2$ and $P_3 \perp_a l_3$.

\ind Hence by theorem~4.49(ii) $P_3 \meets_a l_3$,

\ind so $b_3 \out P_3$,

\ind so $a,b_1,b_2,b_3$ are contraplanar.

\ind Since $P_1 \perp l_1$ and $l_1 \liesin P_2$, we have $P_1 \perp P_2$,

\ind so by theorem~4.57(i) $P_1 \apart P_2$,

\ind so $P_1 \meets_{l_3} P_2$,

\ind so $P_1 \perp_{l_3} P_2$.

\ind Similarly $P_1 \perp_{l_2} P_3$ and $P_2 \perp_{l_1} P_3$.

This shows that any orthogonal coordinate frame has the stated properties. \qed
}

\theorem 4.78. For any orthogonal coordinate frame $(a,b_1,b_2,b_3)$, with
coordinate axes $l_1,l_2,l_3$ and coordinate planes $P_1,P_2,P_3$, and for any
point $c$, there exist unique planes $Q_1,Q_2,Q_3$ and unique lines
$m_1,m_2,m_3$ such that

\item{(i)} $c \in Q_1,Q_2,Q_3$ and $Q_1 \perp l_1$ and $Q_2 \perp l_2$ and $Q_3
\perp l_3$,

\item{(ii)} $c \in m_1,m_2,m_3$ and $P_1 \perp m_1$ and $P_2 \perp m_2$ and
$P_3 \perp m_3$,

\item{(iii)} $P_1 \perp Q_2,Q_3$ and $P_2 \perp Q_1,Q_3$ and $P_3 \perp
Q_1,Q_2$,

\item{(iv)} $m_1 \meets_c m_2$ and $m_2 \meets_c m_3$ and $m_3 \meets_c m_1$,

\item{(v)} $Q_1 \meets_c m_1$ and $Q_2 \meets_c m_2$ and $Q_3 \meets_c m_3$,

\item{(vi)} $Q_1 \meets_{m_2} Q_3$ and $Q_2 \meets_{m_3} Q_1$ and $Q_3
\meets_{m_1} Q_2$.

\indentedlayout{

\proof

Consider any point $c$.

\ind By theorem~4.64(i) choose the planes $Q_1,Q_2,Q_3$ such that $c \in
Q_1,Q_2,Q_3$ and $Q_1 \perp l_1$ and $Q_2 \perp l_2$ and $Q_3 \perp l_3$.

\ind By theorem~4.63 choose the lines $m_1,m_2,m_3$ such that $c \in
m_1,m_2,m_3$ and $P_1 \perp m_1$ and $P_2 \perp m_2$ and $P_3 \perp m_3$.

\smallbreak

\ind (i) and (ii) thus hold by construction and guarantee uniqueness of
$Q_1,Q_2,Q_3,m_1,m_2,m_3$.

\medbreak

\ind (iii)

\ind Since $l_2 \liesin P_1$ and $Q_2 \perp l_2$, this means $P_1 \perp Q_2$.

\ind Similarly $P_1 \perp Q_3$ and $P_2 \perp Q_1,Q_3$ and $P_3 \perp
Q_1,Q_2$.

\medbreak

\ind (We shall prove (iv) at the end.)

\medbreak

\ind (v)

\ind Since $Q_1 \perp l_1 \perp P_1 \perp m_1$ theorem~4.61(ii) gives $m_1
\liesout Q_1$.

\ind Similarly $m_2 \liesout Q_2$ and $m_3 \liesout Q_3$.

\ind Since $c \in Q_1,Q_2,Q_3,m_1,m_2,m_3$ this implies $Q_1 \meets_c m_1$
and $Q_2 \meets_c m_2$ and $Q_3 \meets_c m_3$.

\medbreak

\ind (vi)

\ind Since $Q_1 \perp l_1 \perp l_3 \perp Q_3$ theorem~4.61(i) gives $Q_1
\apart Q_3$.

\ind Similarly $Q_2 \apart Q_1$ and $Q_3 \apart Q_2$.

\ind Since $P_2 \perp Q_1,m_2$ and $c \in Q_1,m_2$, theorem~4.57(vi) gives
$m_2 \liesin Q_1$,

\ind and similarly $m_2 \liesin Q_3$ and $m_3 \liesin Q_2,Q_1$ and
$m_1 \liesin Q_3,Q_2$.

\ind Hence $Q_1 \meets_{m_2} Q_3$ and $Q_2 \meets_{m_3} Q_1$ and
$Q_3 \meets_{m_1} Q_2$.

\medbreak

\ind (iv)

\ind By parts~(v,vi) $m_1 \liesout Q_1$ and $m_2 \liesin Q_1$,

\ind so by theorem~1.13(b$''$) $m_1 \apart m_2$.

\ind By part~(ii) $c \in m_1,m_2$.

\ind Thus $m_1 \meets_c m_2$.

\ind Similarly $m_2 \meets_c m_3$ and $m_3 \meets_c m_1$,

\smallskip

The theorem is proved. \qed }

\theorem 4.79. For any orthogonal coordinate frame $(a,b_1,b_2,b_3)$, with
coordinate axes $l_1,l_2,l_3$,
$$ \forall c,d\ (c \apart d \iff \pi_{l_1}(c) \apart \pi_{l_1}(d) \OR
\pi_{l_2}(c) \apart \pi_{l_2}(d) \OR
\pi_{l_3}(c) \apart \pi_{l_3}(d)). $$

\indentedlayout{

\proof

Consider any points $c,d$.

\ind Construct planes $Q_1,Q_2,Q_3$ and lines $m_1,m_2,m_3$ corresponding to
$c$, as in theorem~4.78.

\ind Then
$$\eqqalign\ {
c \apart d
&\iff d \out Q_1 \OR d \out m_1 &\text{since $Q_1 \meets_c m_1$}\cr
&\iff d \out Q_1 \OR d \out Q_2 \OR d \out Q_3
&\text{since $Q_2 \meets_{m_1} Q_3$}\cr
&\iff \pi_{l_1}(c) \apart \pi_{l_1}(d) \OR
\pi_{l_2}(c) \apart \pi_{l_2}(d) \OR
\pi_{l_3}(c) \apart \pi_{l_3}(d)
&\text{by theorem~4.70(iii)}\cr
}$$

This shows that $\forall c,d\ (c \apart d \iff \pi_{l_1}(c) \apart \pi_{l_1}(d)
\OR \pi_{l_2}(c) \apart \pi_{l_2}(d) \OR \pi_{l_3}(c) \apart \pi_{l_3}(d))$.
\qed }

\subhead{4.6. Reflection of a point in a plane}
We shall define a relation $R(a,P,a^*)$, meaning that $a^*$ is the reflection of
$a$ in the plane $P$; but first we must define a restricted version
$R_0(a,P,a^*)$, which applies when $a,a^* \out P$.

\defn For any plane $P$ and points $a,a^*$, define
$$ R_0(a,P,a^*) \quad\text{iff}\quad a \apart a^* \and P \text{ is the mediator
of } a
\text{ and } a^*. $$

\theorem 4.80.

\item{(i)} $\forall P\ \forall a,a^*\ (R_0(a,P,a^*) \imp a \simapart_P a^*)$

\item{(ii)} $\forall P\ \forall a,a^*\ (R_0(a,P,a^*) \iff R_0(a^*,P,a))$

\item{(iii)} $\forall P\ \forall a\out P\ \exists!a^*\ R_0(a,P,a^*)$

\item{(iv)} $\forall P\ \forall a,a^*,b,b^*\ (R_0(a,P,a^*) \and R_0(b,P,b^*)
\imp \seg ab \cong \seg{a^*}{b^*} \and \seg{a^*}b \cong \seg a{b^*})$

\indentedlayout{

\proof

(i)

Consider any plane $P$ and any points $a,a^*$ such that $R_0(a,P,a^*)$.

\ind Then $a \apart a^*$ and $P$ is the mediator of $a$ and $a^*$,

\ind so by theorem~4.47(ii) $a \simapart_P a^*$.

This shows that $\forall P\ \forall a,a^*\ (R_0(a,P,a^*) \imp a \simapart_P
a^*)$.

\medbreak

(ii) is immediate from the definition of a mediator.

\medbreak

(iii) simply restates theorem~4.54.

\medbreak

(iv)

Consider any plane $P$ and $a,a^*,b,b^*$ such that $R_0(a,P,a^*)$ and
$R_0(b,P,b^*)$.

\ind By part~(i) $a \simapart_P a^*$ and $b \simapart_P b^*$,

\ind so $a,a^*,b,b^* \out P$,

\ind and $a \sim_P b \OR a^* \sim_P b$.

\ind Suppose $a \sim_P b$.

\iind Then $a \simapart_P b^*$,

\iind so choose a point $d \from P$ such that $\B(a,d,b^*)$.

\iind By theorem~2.40(ix) $d \in \seg a{b^*}$.

\iind Since $P$ is the mediator of $a$ and $a^*$, and of $b$ and $b^*$, we have
$\seg ad \cong \seg{a^*}d$ and $\seg bd \cong \seg{b^*}d$.

\iind Theorem~4.7(i) says $\seg a{b^*} \shorter \seg{a^*}b \imp d
\out \seg a{b^*} \OR \seg ad \shorter \seg{a^*}d \OR \seg d{b^*} \shorter \seg
db$,

\iind so $\seg a{b^*} \longereq \seg{a^*}b$.

\iind Also, $a^* \simapart_P b$,

\iind so choose a point $d^* \from P$ such that $\B(a^*,d^*,b)$.

\iind By theorem~2.40(ix) $d^* \in \seg{a^*}b$.

\iind Since $P$ is the mediator of $a$ and $a^*$, and of $b$ and $b^*$, we have
$\seg a{d^*} \cong \seg{a^*}{d^*}$ and $\seg b{d^*} \cong \seg{b^*}{d^*}$.

\iind Theorem~4.7(i) says $\seg{a^*}b \shorter \seg a{b^*} \imp d^* \out
\seg{a^*}b \OR \seg{a^*}{d^*} \shorter \seg a{d^*} \OR \seg{d^*}b \shorter
\seg{d^*}{b^*}$,

\iind so $\seg{a^*}b \longereq \seg a{b^*}$.

\iind Thus $\seg{a^*}b \cong \seg a{b^*}$.

\iind Theorem~4.7(v) says $\B(a,d,b^*) \and \seg ad \longereq
\seg{a^*}d \and \seg d{b^*} \longereq \seg db \and \seg a{b^*} \shortereq
\seg{a^*}b \imp \B(a^*,d,b)$,

\iind so $\B(a^*,d,b)$.

\iind By theorem~4.32(i) (opposite angles) $\angle adb \cong
\angle{a^*}d{b^*}$,

\iind so by theorem126(ii) (side-angle-side) $\seg ab \cong \seg{a^*}{b^*}$.

\ind This shows that $a \sim_P b \imp \seg{a^*}b \cong \seg a{b^*} \and
\seg ab \cong \seg {a^*}{b^*}$.

\ind Similarly $a^* \sim_P b \imp \seg ab \cong \seg{a^*}{b^*} \and
\seg{a^*}b \cong \seg a{b^*}$.

\ind Thus in both cases $\seg ab \cong \seg{a^*}{b^*} \and
\seg{a^*}b \cong \seg a{b^*}$.

This shows that $\forall P\ \forall a,a^*,b,b^*\ (R_0(a,P,a^*) \and R_0(b,P,b^*)
\imp \seg ab \cong \seg{a^*}{b^*} \and \seg{a^*}b \cong \seg a{b^*})$. \qed }

\defn For any plane $P$ and points $a,a^*$ define
$$ R(a,P,a^*) \quad\text{iff}\quad \forall b,b^*\ (R_0(b,P,b^*) \imp \seg ab
\cong
\seg{a^*}{b^*}). $$

\theorem 4.81.

\item{(i)} $\forall P\ \forall a,a^*\ (R(a,P,a^*) \iff R(a^*,P,a))$

\item{(ii)} $\forall P\ \forall a\from P\ R(a,P,a)$

\item{(iii)} $\forall P\ \forall a,a^*\ (R_0(a,P,a^*) \imp R(a,P,a^*))$

\item{(iv)} $\forall P\ \forall^\# a,a^*\ (R(a,P,a^*) \imp R_0(a,P,a^*))$

\item{(v)} $\forall P\ \forall a\ \exists!a^*\ R(a,P,a^*)$

\item{(vi)} $\forall P\ \forall a,a^*,b,b^*\ (R(a,P,a^*) \and R(b,P,b^*) \imp
\seg ab \cong \seg{a^*}{b^*})$

\indentedlayout{

\proof

(i) follows immediately from theorem~4.80(ii).

\medbreak

(ii)

Consider any plane $P$ and any point $a\from P$.

\ind Consider any points $b,b^*$ such that $R_0(b,P,b^*)$.

\iind Then $P$ is the mediator of $b$ and $b^*$,

\iind so $\seg ab \cong \seg a{b^*}$.

\ind This shows that $\forall b,b^*\ R_0(b,P,b^*) \imp \seg ab \cong \seg
a{b^*}$,

\ind i.e., $R(a,P,a)$.

This shows that $\forall P\ \forall a\from P\ R(a,P,a)$.

\medbreak

(iii)

Consider any plane $P$ and any points $a,a^*$ such that $R_0(a,P,a^*)$.

\ind Consider any points $b,b^*$ such that $R_0(b,P,b^*)$.

\iind By theorem~4.80(iv) $\seg ab \cong \seg{a^*}{b^*}$.

\ind This shows that $\forall b,b^*\ (R_0(b,P,b^*) \imp \seg ab \cong
\seg{a^*}{b^*})$,

\ind i.e., $R(a,P,a^*)$.

This shows that $\forall P\ \forall a,a^*\ (R_0(a,P,a^*) \imp R(a,P,a^*))$.

\medbreak

(iv)

Consider any plane $P$ and any separate points $a,a^*$ such that $R(a,P,a^*)$.

\ind By theorem~4.47(i) choose the plane $Q$ as the mediator of $a$ and $a^*$.

\ind By theorem~2.10 choose a point $b \out P,Q$.

\ind By theorem~4.80(iii) choose the point $b^*$ such that $R_0(b,P,b^*)$.

\ind By theorem~4.80(ii) $R_0(b^*,P,b)$,

\ind and hence, since $R(a,P,a^*)$, we have $\seg a{b^*} \cong \seg{a^*}b$.

\ind Since $b \out Q$ theorem~4.47(v) gives $\seg ab \incong \seg{a^*}b$.

\ind Hence $\seg ab \incong \seg a{b^*}$,

\ind so by theorem~4.47(v) $a \out P$,

\ind so by theorem~4.80(iii) choose the point $a^\dagger$ such that
$R_0(a,P,a^\dagger)$.

\ind Since $R(a,P,a^*)$, we have $\seg aa \cong \seg{a^*}{a^\dagger}$,

\ind so by theorem~4.4(iv) $a^* = a^\dagger$,

\ind so $R_0(a,P,a^*)$.

This shows that $\forall P\ \forall^\# a,a^*\ (R(a,P,a^*) \imp R_0(a,P,a^*))$.

\medbreak

(v)

Consider any plane $P$ and any point $a$.

\ind By theorem~2.7(iv) choose separate points $c_1,c_2\from P$.

\ind By theorem~4.44(i) choose the line $l_1$ such $P \perp_{c_1} l_1$ and
choose the line $l_2$ such that $P \perp_{c_2} l_2$.

\ind By theorem~4.49(v) $l_1 \apart l_2$,

\ind so by theorem~4.59(ii) $l_1 \parallel l_2$,

\ind so by theorem~2.30 $a \out l_1;l_2$.

\ind Choose $l$ as $l_1$ or $l_2$ such that $a \out l$, and choose $c_0$ as
$c_1$ or $c_2$ respectively.

\ind Thus we have $P \perp_{c_0} l$.

\ind Choose a point $c\from l$ such that $c \apart c_0$.

\ind By axiom~4.2 choose a point $c^*$ such that $\B(c,c_0,c^*)$ and $\seg
c{c_0} \cong \seg{c^*}{c_0}$.

\ind Then $c \apart c^*$ and $c^* \in cc_0 = l$.

\ind By theorem~4.50(i) $P$ is the mediator of $c$ and $c^*$.

\ind So $R_0(c,P,c^*)$.

\ind Since $a \out l = cc^*$, choose the plane $Q$ such that $a \in Q$ and
$l \liesin Q$.

\ind Then $c,c_0,c^* \in l \liesin Q$.

\ind Since $P \perp l$ and $l \liesin Q$, we have $P \perp Q$.

\ind By theorem~4.15(iv) choose the point $a^*$ such that $a \sim_{lQ} a^*$ and
$\seg ac \cong \seg{a^*}{c^*}$ and $\seg a{c^*} \cong \seg{a^*}c$.

\ind Then $a,a^* \in Q$ and $a,a^* \out l$,

\ind so $a,a^* \apart c,c^*$.

\ind Suppose $a \out P$.

\iind By theorem~4.47(v) $\seg ac \incong \seg a{c^*} \cong \seg{a^*}c$,

\iind so $a \apart a^*$.

\ind This shows that $a \out P \imp a \apart a^*$.~(1)

\ind Suppose $a \apart a^*$.

\iind By theorem~4.38(ii) choose the midpoint $a_0$ of $a$ and $a^*$.

\iind Then $a_0 \in aa^* \liesin Q$, and $\seg{a_0}a \cong \seg{a_0}{a^*}$, and
by theorem~4.38(i) $\B(a,a_0,a^*)$.

\iind An instance of theorem~4.10(iii) is $\seg a{a_0} \cong \seg{a^*}{a_0}
\and \seg{a_0}{a^*} \cong \seg{a_0}a \and \seg a{a^*} \cong \seg{a^*}a
\and {\seg ac \cong \seg{a^*}{c^*}} \and
\seg{a^*}c \cong \seg a{c^*} \imp \seg{a_0}c \cong \seg{a_0}{c^*}$,

\iind so $\seg{a_0}c \cong \seg{a_0}{c^*}$,

\iind so by theorem~4.47(vi) $a_0 \in P$.

\iind An instance of theorem~4.10(iii) is $\seg c{c_0} \cong \seg{c^*}{c_0}
\and \seg{c_0}{c^*} \cong \seg{c_0}c \and \seg c{c^*} \cong \seg{c^*}c \and
\seg ca \cong \seg{c^*}{a^*} \and {\seg{c^*}a \cong \seg c{a^*}}
\imp \seg{c_0}a \cong \seg{c_0}{a^*}$,

\iind so $\seg{c_0}a \cong \seg{c_0}{a^*}$,

\iind so $\triangle{c_0}{a_0}a \cong \triangle{c_0}{a_0}{a^*}$.

\iind Since $a \sim_{lQ} a^*$ and $\B(a,a_0,a^*)$, we have $a_0 \out l$,

\iind so $a_0 \apart c_0$.

\iind Hence by theorem~4.24(ii) (side-side-side) $\angle{c_0}{a_0}a \cong
\angle{c_0}{a_0}{a^*}$,

\iind so $\angle{c_0}{a_0}a$ is right,

\iind so $c_0a_0 \perp_{a_0} aa^*$.

\iind Since $P \perp Q$, choose a line $l'\liesin Q$ such that $P \perp_{a_0}
l'$.

\iind Since $c_0a_0 \liesin P$, theorem~4.49(iv) gives $c_0a_0 \perp_{a_0} l'$.

\iind But also $c_0a_0,aa^*,l' \liesin Q$,

\iind so, by the uniqueness part of theorem~4.44(i), $aa^* = l'$,

\iind so $P \perp_{a_0} aa^*$,

\iind so by theorem~4.50(i) $P$ is the mediator of $a$ and $a^*$,

\iind so $R_0(a,P,a^*)$.

\ind This shows that $a \apart a^* \imp R_0(a,P,a^*)$.~(2)

\ind Consider any points $b,b^*$ such that $R_0(b,P,b^*)$.

\iind Then $b \apart b^*$ and $P$ is the mediator of $b$ and $b^*$.

\iind Suppose $\seg ab \incong \seg{a^*}{b^*}$.

\iiind Then $\seg ab \incong \seg a{b^*} \OR \seg a{b^*} \incong
\seg{a^*}{b^*}$.

\iiind Theorem~4.47(v) gives $\seg ab \incong \seg a{b^*} \imp a \out P$,

\iiind and we also have $\seg a{b^*} \incong \seg{a^*}{b^*} \imp a \apart a^*$.

\iiind So, with the help of (1), $a \apart a^*$,

\iiind so by (2) $R_0(a,P,a^*)$,

\iiind so by theorem~4.80(iv) $\seg ab \cong \seg{a^*}{b^*}$,

\iiind contrary to hypothesis.

\iind This shows that $\seg ab \cong \seg{a^*}{b^*}$.

\ind This shows that $\forall b,b^*\ (R_0(b,P,b^*) \imp \seg ab \cong
\seg{a^*}{b^*})$,

\ind i.e., $R(a,P,a^*)$.

\ind Thus $\exists a^*\ R(a,P,a^*)$.

\ind To show uniqueness consider any points $a_1,a_2$ such that $R(a,P,a_1)$ and
$R(a,P,a_2)$.

\iind Suppose $a_1 \apart a_2$.

\iiind By theorem~4.47(i) choose the plane $Q$ as the mediator of $a_1$ and
$a_2$.

\iiind By theorem~2.10 choose a point $b \out P,Q$.

\iiind By theorem~4.80(iii) choose the point $b^*$ such that $R_0(b,P,b^*)$.

\iiind Then $R_0(b^*,P,b)$, so $\seg{a_1}b \cong \seg a{b^*} \cong \seg{a_2}b$.

\iiind But since $b \out Q$ theorem~4.47(v) gives $\seg{a_1}b \incong
\seg{a_2}b$.

\iiind This is a contradiction.

\iind This shows that $a_1 = a_2$.

\ind This shows that $\exists^{\le1} a^*\ R(a,P,a^*)$.

\ind Thus $\exists!a^*\ R(a,P,a^*)$.

This shows that $\forall P\ \forall a\ \exists!a^*\ R(a,P,a^*)$.

\medbreak

(vi)

Consider any plane $P$ and any points $a,a^*,b,b^*$ such that $R(a,P,a^*)$ and
$R(b,P,b^*)$.

\ind Suppose $\seg ab \incong \seg{a^*}{b^*}$.

\iind Then $\seg ab \incong \seg{a^*}b \OR \seg{a^*}b \incong \seg{a^*}{b^*}$,

\iind so $a \apart a^* \OR b \apart b^*$.

\iind Suppose $a \apart a^*$.

\iiind Then by part~(iv) $R_0(a,P,a^*)$

\iiind so $\seg ab \cong \seg{a^*}{b^*}$.

\iind This shows that $a \apart a^* \imp \seg ab \cong \seg{a^*}{b^*}$.

\iind Similarly $b \apart b^* \imp \seg ab \cong \seg{a^*}{b^*}$.

\iind Thus in both cases $\seg ab \cong \seg{a^*}{b^*}$,

\iind contrary to hypothesis.

\ind This shows that $\seg ab \cong \seg{a^*}{b^*}$.

This shows that $\forall P\ \forall a,a^*,b,b^*\ (R(a,P,a^*) \and R(b,P,b^*)
\imp \seg ab \cong \seg{a^*}{b^*})$. \qed }

\subhead{4.7. Transporting a point from one line to another}
There is a unique isometry mapping a line $ab$ to a line $a'b'$ such that $a$
maps to $a'$ and $b$ maps to $b'$ (provided $\seg ab \cong \seg{a'}{b'}$). We
shall express this isometry by means of a relation $T_{ab}^{a'b'}$ between
points of $ab$ and points of $a'b'$, such that $T_{ab}^{a'b'}(c,c')$ holds iff
$c$ maps to $c'$.

\theorem 4.82. For any lines $l,l'$ and points $a,b,c \from l$ and
$a',b',c' \from l'$ such that $a \apart b$ and $a' \apart b'$ and $\C ab$ and
$\C ac$,

\item{(i)} $b \simapart_{al} c \and b' \sim_{a'l'} c' \imp \l bc$

\item{(ii)} $b \sim_{al} c \and \C bc \imp b' \sim_{a'l'} c'$

\item{(iii)} $b \simapart_{al} c \and \C bc \imp b' \simapart_{a'l'} c'$

\indentedlayout{

\proof

Consider any lines $l,l'$ and points $a,b,c,a',b',c'$ as stated.

\ind Theorem~4.7(ii) gives $\B(b,a,c) \imp \B(b',a',c') \OR \s ab \OR \s ac \OR
\l bc$.

\ind This implies (i) and (iii).

\medbreak

\ind (ii)

\ind Suppose $b \sim_{al} c$ and $\C bc$.

\iind Then $a \apart b,c$, so $a' \apart b',c'$,

\iind so $b' \sim_{a'l'} c' \OR b' \simapart_{a'l'} c'$.

\iind If $b' \simapart_{a'l'} c'$ then by part~(iii) (with primed and unprimed
variables swapped) $b \simapart_{al} c$, which is false.

\iind So $b' \sim_{a'l'} c'$.

\ind This shows that $b \sim_{al} c \and \C bc \imp b' \sim_{a'l'} c'$.

This proves the theorem. \qed }

\defn For any separate points $a,b$ and separate points $a',b'$ such that
$\seg ab \cong \seg{a'}{b'}$, define a binary relation $T_{ab}^{a'b'}$ between
points $c,c'$ by
$$ T_{ab}^{a'b'}(c,c') \quad\text{iff}\quad c \in ab \and c' \in a'b' \and
\C ac \and \C bc. $$

\theorem 4.83. For any separate points $a,b$ and separate points $a',b'$ such
that $\seg ab \cong \seg{a'}{b'}$ (and, in the case of (iv), any separate points
$a'',b''$ such that $\seg{a'}{b'} \cong \seg{a''}{b''}$),

\item{(i)} $T_{ab}^{a'b'}(a,a') \and T_{ab}^{a'b'}(b,b')$

\item{(ii)} $\forall c\from ab\ T_{ab}^{ab}(c,c)$

\item{(iii)} $\forall c,c'\ (T_{ab}^{a'b'}(c,c') \imp T_{a'b'}^{ab}(c',c))$

\item{(iv)} $\forall c,c',c''\ (T_{ab}^{a'b'}(c, c') \and
T_{a'b'}^{a''b''}(c',c'') \imp T_{ab}^{a''b''}(c,c''))$

\item{(v)} $\forall c\from ab\ \exists!c'\ T_{ab}^{a'b'}(c,c')$

\item{(vi)} $\forall c,c',d,d'\ (T_{ab}^{a'b'}(c,c') \and \C ad \and \C bd
\imp \C cd)$

\item{(vii)} $\forall c,c',d,d'\ (T_{ab}^{a'b'}(c,c') \and
T_{ab}^{a'b'}(d,d') \imp \C cd)$

\item{(viii)} $\forall c,c',d,d'\ (T_{ab}^{a'b'}(c,c') \and
T_{ab}^{a'b'}(d,d') \imp (c \apart d \iff c' \apart d'))$

\item{(ix)} $\forall d,d',e,e',f,f'\ (T_{ab}^{a'b'}(c,c') \and
T_{ab}^{a'b'}(d,d') \and T_{ab}^{a'b'}(e,e') \imp \newline (\B(c,d,e) \iff
\B(c',d',e')))$

\indentedlayout{

\proof

Consider any points $a,b,a',b',a'',b''$ as stated.

\ind (i), (ii), (iii) and (iv) are immediate.

\medbreak

\ind (v)

\ind Consider any point $c \from ab$.

\iind Theorem~4.15(i) gives $\exists c'\ T_{ab}^{a'b'}(c,c')$.

\iind To show uniqueness consider any points $c',c''$ such that
$T_{ab}^{a'b'}(c,c')$ and $T_{ab}^{a'b'}(c,c'')$.

\iiind Then $c',c'' \in a'b'$ and $\seg ac \cong \seg{a'}{c'}, \seg{a'}{c''}$
and $\seg bc \cong \seg{b'}{c'},\seg{b'}{c''}$.

\iiind Since $a \apart b$ theorem~2.23(ix) gives $c \sim_a b \OR c \sim_b a$.

\iiind Suppose $c \sim_a b$.

\iiiind Then by theorem~4.82(ii) $c',c'' \sim_{a'} b$,

\iiiind so by theorem~4.3(iv) $c' = c''$.

\iiind This shows that $c \sim_a b \imp c' = c''$.

\iiind Similarly $c \sim_b a \imp c' = c''$.

\iiind Thus in both cases $c' = c''$.

\iind This shows that $\exists^{\le1} c'\ T_{ab}^{a'b'}(c,c')$.

\ind This shows that $\forall c\from ab\ \exists! c'\ T_{ab}^{a'b'}(c,c')$.

\medbreak

\ind (vi)

\ind Consider any points $c,c',d,d'$ such $T_{ab}^{a'b'}(c,c')$ and $\C ad$ and
$\C bd$.

\iind By theorem~4.10(iii) $\C cd$.

\ind This shows that $\forall c,c',d,d'\ (T_{ab}^{a'b'}(c,c') \and \C ad \and \C
bd \imp \C cd)$.

\medbreak

\ind (vii) is just a special case of part~(vi).

\medbreak

\ind (viii) follows immediately from part~(vii) and theorem~4.4(v).

\medbreak

\ind (ix)

\ind Consider any points $d,d',e,e',f,f'$ such that $T_{ab}^{a'b'}(c,c')$ and
$T_{ab}^{a'b'}(d,d')$ and $T_{ab}^{a'b'}(e,e')$.

\iind By part~(vii) $\C cd$ and $\C de$ and $\C ce$,

\iind so by theorem~4.6(vi) $\B(c,d,e) \iff \seg cd, \seg de \shorter \seg ce
\iff \seg{c'}{d'}, \seg{d'}{e'} \shorter \seg{c'}{e'}
\iff \B(c',d',e')$.

\ind This shows that $\forall d,d',e,e',f,f'\ (T_{ab}^{a'b'}(c,c') \and
T_{ab}^{a'b'}(d,d') \and T_{ab}^{a'b'}(e,e') \imp (\B(c,d,e) \iff
\B(c',d',e')))$.

This proves the theorem. \qed }

\defn An \i{isometry} from a line $l$ to a line $l'$ is a function
$f:points(l)\to points(l')$ such that $\forall a,b\from l\ \seg ab \cong
\seg{f(a)}{f(b)}$.

\theorem 4.84. For any lines $l,l'$,

\item{(i)} for any separate $a,b\from l$ and separate $a',b'\from l'$ such that
$\C ab$, there is a unique isometry $f$ from $l$ to $l'$ such that $f(a)=a'$ and
$f(b)=b'$, given by $\forall c\from l\ T_{ab}^{a'b'}(c,f(c))$;

\medskip\f
and, for any isometry $f$ from $l$ to $l'$,

\item{(ii)} $f$ is a positive bijection between $points(l)$ and $points(l')$

\item{(iii)} $\forall a,b,c \from l\ (\B(a,b,c) \iff \B(f(a),f(b),f(c)))$

\item{(iv)} $\forall a,b,c \from l\ (b \sim_a c \iff f(b) \sim_{f(a)} f(c))$

\item{(v)} $\forall a,b,c,d \from l\ (\T(a,b,c,d) \iff
\T(f(a),f(b),f(c),f(d)))$.

\indentedlayout{

\proof

Consider any lines $l,l'$.

\ind (i)

\ind Consider any separate points $a,b\from l$ and separate points $a',b'\from
l'$ such that $\C ab$.

\iind Define a function $f:points(l)\to points(l')$ as follows.

\iind For any point $c\from l$, $f(c)$ is the point given by theorem~4.83(v)
such that $T_{ab}^{a'b'}(c,f(c))$.

\iind By theorem~4.83(vii) $f$ is an isometry from $l$ to $l'$,

\iind and by theorem~4.83(i) $f(a)=a'$ and $f(b)=b'$.

\iind Consider any isometry $g$ from $l$ to $l'$ such that $g(a)=a'$ and
$g(b)=b'$.

\iiind Consider any point $c\from l$.

\iiiind Then $\seg ac \cong \seg{a'}{g(c)}$ and $\seg bc \cong \seg{b'}{g(c)}$,

\iiiind so $T_{ab}^{a'b'}(c,g(c))$,

\iiiind so by theorem~4.83(v) $f(c)=g(c)$.

\iiind This shows that $f=g$.

\iind This shows that $f$ is the only isometry from $l$ to $l'$ such that
$f(a)=a'$ and $f(b)=b'$.

\ind This proves part~(i).

\medbreak

\ind Consider any isometry $f$ from $l$ to $l'$.

\iind (ii)

\iind By theorem~4.4(iv) $\forall a,b\from l\ (a \apart b \iff \seg aa
\shorter \seg ab \iff \seg{f(a)}{f(a)} \shorter \seg{f(a)}{f(b)} \iff f(a)
\apart f(b))$.

\iind Consider any point $c' \from l'$.

\iiind By theorem~4.83(v) choose the point $c \from l$ such that
$T_{a'b'}^{ab}(c',c)$.

\iiind By theorem~4.83(iii) $T_{ab}^{a'b'}(c,c')$,

\iiind so by part~(i) $c'=f(c)$.

\iind This shows that $f$ is surjective.

\iind Thus $f$ is a positive bijection.

\medbreak

\iind (iii) follows immediately from theorem~4.83(ix).

\medbreak

\iind (iv)

\iind Consider any points $a,b,c\from l$.

\iiind Suppose $b \sim_a c$.

\iiiind Choose a point $d$ such that $\B(d,a,b)$ and $\B(d,a,c)$.

\iiiind Then $d \in ab = l$,

\iiiind and by part~(iii) $\B(f(d),f(a),f(b))$ and $\B(f(d),f(a),f(c))$,

\iiiind so $f(b) \sim_{f(a)} f(c)$.

\iiind This shows that $b \sim_a c \imp f(b) \sim_{f(a)} f(c)$.

\iiind Suppose that $f(b) \sim_{f(a)} f(c)$.

\iiiind Then $f(b),f(c) \apart f(a)$,

\iiiind so by part~(ii) $b,c \apart a$,

\iiiind so $b \sim_{al} c \OR b \simapart_{al} c$.

\iiiind If $b \simapart_{al} c$, i.e., $\B(b,a,c)$, then by part~(iii)
$\B(f(b),f(a),f(c))$, contrary to hypothesis.

\iiiind So $b \sim_{al} c$, i.e., $b \sim_a c$.

\iiind This shows that $f(b) \sim_{f(a)} f(c) \imp b \sim_a c$.

\iind This shows that $\forall a,b,c\from l\ (b \sim_a c \iff f(b) \sim_{f(a)}
f(c))$.

\medbreak

\iind (v)

\iind Consider any points $a,b,c,d \from l$.

\iiind Suppose $\T(a,b,c,d)$.

\iiiind Choose points $e_1,e_2$ such that $\B(e_1,a,b)$ and $\B(a,b,e_2)$ and
$\B(e_1,c,d)$ and $\B(c,d,e_2)$.

\iiiind Then $e_1,e_2 \in ab = l$,

\iiiind and by part~(iii) $\B(f(e_1),f(a),f(b))$ and $\B(f(a),f(b),f(e_2))$
and $\B(f(e_1),f(c),f(d))$ and $\B(f(c),f(d),f(e_2))$,

\iiiind so $\T(f(a),f(b),f(c),f(d))$.

\iiind This shows that $\T(a,b,c,d) \imp \T(f(a),f(b),f(c),f(d))$.

\iiind Suppose $\T(f(a),f(b),f(c),f(d))$.

\iiiind Choose points $e_1',e_2'$ such that $\B(e_1',f(a),f(b))$ and
$\B(f(a),f(b),e_2')$ and $\B(e_1',f(c),f(d))$ and $\B(f(c),f(d),e_2')$.

\iiiind Then $e_1',e_2' \in f(a)f(b) = l'$,

\iiiind so choose points $e_1,e_2 \from l$ such that $f(e_1)=e_1'$ and
$f(e_2)=e_2'$;

\iiiind then by part~(iii) $\B(e_1,a,b)$ and $\B(a,b,e_2)$
and $\B(e_1,c,d)$ and $\B(c,d,e_2)$,

\iiiind so $\T(a,b,c,d)$.

\iiind This shows that $\T(f(a),f(b),f(c),f(d)) \imp \T(a,b,c,d)$.

\iind This shows that $\forall a,b,c,d \from l\ (\T(a,b,c,d) \iff
\T(f(a),f(b),f(c),f(d)))$.

\ind This proves parts~(ii,iii,iv,v) for any isometry $f$ from $l$ to $l'$.

This proves the theorem. \qed }

\defn An \i{autometry} on a line $l$ is an isometry from $l$ to $l$ such that
\newline
$\forall^\# a,b\from l\ \T(a,b,f(a),f(b))$.

\theorem 4.85. For any line $l$, and for any points $a,a' \from l$, there is
a unique autometry $f$ on $l$ such that $f(a) = a'$.

\medskip\f
(This autometry will be called $f_a^{a'}$.)

\indentedlayout{

\proof

Consider any line $l$ and any points $a,a' \from l$.

\ind By theorem~2.11 choose points $b,c\from l$ such that $\B(b,a,c)$ and
$\B(b,a',c)$.

\ind By axiom~4.2 choose a point $b'$ such that $\B(b',a',c)$ and $\C ab$.

\ind Then $a \sim_b a'$ and $b \sim_{a'} b'$,

\ind so by theorem~2.27(ix) $\T(b,a,b,a')$ and $\T(a',b,a',b')$,

\ind so by theorem~2.27(ii,v) $\T(a,b,a',b')$.

\ind Choose the isometry $f$ from $l$ to $l$ such that $f(a)=a'$ and $f(b)=b'$.

\ind Consider any separate points $d,e\from l$.

\iind Then by theorem~2.27(vi) $\T(a,b,d,e) \OR \T(b,a,d,e)$.

\iind Suppose $\T(a,b,d,e)$.

\iiind Then by theorem~4.84(v) $\T(a',b',f(d),f(e))$,

\iiind so by theorem~2.27(iv,v) $\T(d,e,f(d),f(e))$.

\iind This shows that $\T(a,b,d,e) \imp \T(d,e,f(d),f(e))$.

\iind Similarly $\T(b,a,d,e) \imp \T(d,e,f(d),f(e))$.

\iind Thus in both cases $\T(d,e,f(d),f(e))$.

\ind This shows that $\forall^\# d,e\from l\ \T(d,e,f(d),f(e))$.

\ind Thus $f$ is an autometry on $l$.

\ind To show uniqueness consider any autometry $g$ on $l$ such that $g(a)=a'$.

\iind Then $\seg{a'}{b'} \cong \seg ab \cong \seg{a'}{g(b)}$,

\iind and $\T(a,b,a',b')$ and $\T(a,b,a',g(b))$,

\iind so by theorem~2.27(iv,v) $\T(a',b',a',g(b))$,

\iind so by theorem~2.27(ix) $b' \sim_{a'} g(b)$,

\iind so by theorem~4.3(iv) $b' = g(b)$,

\iind so by theorem~4.84(i) $f=g$.

\ind This shows that $f$ is the only autometry mapping $a$ to $a'$.

This proves the theorem. \qed }

\subhead{4.8. Transporting a point from one plane to another}
There is a unique isometry mapping a plane $abc$ to a plane $a'b'c'$ such that
$a$ maps to $a'$, $b$ maps to $b'$, and $c$ maps to $c'$ (provided $\triangle
abc \cong \triangle{a'}{b'}{c'}$). We shall express this isometry by means of a
relation $T_{abc}^{a'b'c'}$ between points of $abc$ and points of $a'b'c'$, such
that $T_{abc}^{a'b'c'}(d,d')$ holds iff $d$ maps to $d'$.

\theorem 4.86. For any planes $P,P'$ and points $a,b,c,d\from P$ and
$a',b',c',d'\from P'$ such that $a \apart b$ and $a' \apart b'$ and $\C ab$ and
$\C ac$ and $\C bc$ and $\C ad$ and $\C bd$,

\item{(i)} $c \sim_{ab,P} d \and c' \sim_{a'b',P'} d' \imp \C cd$

\item{(ii)} $c \simapart_{ab,P} d \and c' \simapart_{a'b',P'} d' \imp \C cd$

\item{(iii)} $c \simapart_{ab,P} d \and c' \sim_{a'b',P'} d' \imp \l cd$

\item{(iv)} $c \sim_{ab,P} d \and \C cd \imp c' \sim_{a'b',P'} d'$

\item{(v)} $c \simapart_{ab,P} d \and \C cd \imp c' \simapart_{a'b',P'} d'$

\indentedlayout{

\proof

Consider any planes $P,P'$ and points $a,b,c,d,a',b',c',d'$ as stated.

\ind Then $\triangle abc \cong \triangle{a'}{b'}{c'}$ and $\triangle abd \cong
\triangle{a'}{b'}{d'}$.

\ind (i)

\ind Suppose $c \sim_{ab,P} d$ and $c' \sim_{a'b',P'} d'$.

\iind Then $c,d \out ab$ and $c',d' \out a'b'$,

\iind so $c,d \apart a$ and $c',d' \apart a'$,

\iind so by theorem~4.24(ii) (side-side-side) $\angle bac \cong
\angle{b'}{a'}{c'}$ and $\angle bad \cong \angle{b'}{a'}{d'}$,

\iind so by theorem~4.29(iv) (subtraction of angles) $\angle cad \cong
\angle{c'}{a'}{d'}$,

\iind so by theorem~4.25(ii) (side-angle-side) $\triangle cad \cong
\triangle{c'}{a'}{d'}$, i.e., $\C cd$.

\ind This shows that $c \sim_{ab,P} d \and c' \sim_{a'b',P'} d' \imp \C cd$.

\medbreak

\ind (ii) is proved just like (i), except using theorem~4.28(iv) (addition of
angles) instead of theorem~4.29(iv) (subtraction of angles).

\medbreak

\ind (iii)

\ind Suppose $c \simapart_{ab,P} d$ and $c' \sim_{a'b',P'} d'$.

\iind Choose a point $e \from ab$ such that $\B(c,e,d)$.

\iind Now, $d \in P$ and $d \out ab$,

\iind so by axiom~4.5 choose points $d^*,e^*$ such that $e^* \in ab$ and
$\B(d,e^*,d^*)$ and $\seg ad \cong \seg a{d^*}$ and $\seg bd \cong \seg b{d^*}$.

\iind Then by theorem~2.17(viii) $d^* \simapart_{ab,P} d \simapart_{ab,P} c$.

\iind Also, $\seg a{d^*} \cong \seg ad \cong \seg{a'}{d'}$ and $\seg b{d^*}
\cong \seg bd \cong \seg{b'}{d'}$,

\iind so by part~(i) (applied to $d^*$ in place of $d$) $\seg c{d^*} \cong
\seg{c'}{d'}$.

\iind Axiom~4.7 gives $\seg dd \shorter \seg d{d^*} \imp \seg ed \shorter \seg
e{d^*} \OR \seg cd \longer \seg c{d^*}$.

\iind Now, since $d \apart d^*$, theorem~4.4(iv) gives $\seg dd \shorter \seg
d{d^*}$,

\iind whereas theorem~4.46(i) gives $\seg ed \cong \seg e{d^*}$,

\iind so we conclude that $\seg cd \longer \seg c{d^*} \cong \seg{c'}{d'}$.

\ind This shows that $c \simapart_{ab,P} d \and c' \sim_{a'b',P'} d' \imp \l
cd$.

\medbreak

\ind (iv)

\ind Suppose $c \sim_{ab,P} d$ and $\C cd$.

\iind Then $c,d \out ab$,

\iind so $a,b,c$ and $a,b,d$ are contralinear,

\iind so by theorem~4.16 $a',b',c'$ and $a',b',d'$ are contralinear,

\iind so $c',d' \out a'b'$,

\iind so $c' \sim_{a'b',P'} d' \OR c' \simapart_{a'b',P'} d'$.

\iind If $c' \simapart_{a'b',P'} d'$ then by part~(iii) $\s cd$, contrary to
hypothesis,

\iind so $c' \sim_{a'b',P'} d'$.

\ind This shows that $c \sim_{ab,P} d \and \C cd \imp c' \sim_{a'b',P'} d'$.

\medbreak

\ind (v) is proved just like (iv), with $\sim_{a'b',P'}$ and
$\simapart_{a'b',P'}$ swapped and $\shorter$ replaced by $\longer$.

This proves the theorem. \qed }

\defn For any contralinear points $a,b,c$ and any contralinear points
$a',b',c'$ such that $\triangle abc \cong \triangle{a'}{b'}{c'}$, define a
binary relation $T_{abc}^{a'b'c'}$ between points $d,d'$ by
$$ T_{abc}^{a'b'c'}(d,d') \quad\text{iff}\quad d \in abc \and d' \in a'b'c'
\and \C ad \and \C bd \and \C cd. $$

\theorem 4.87. For any contralinear points $a,b,c$ and any contralinear points
$a',b',c'$ such that $\triangle abc \cong \triangle{a'}{b'}{c'}$ (and, in the
case of (iv), any contralinear points $a'',b'',c''$ such that
$\triangle{a'}{b'}{c'} \cong \triangle{a''}{b''}{c''}$), defining $T \equiv
T_{abc}^{a'b'c'}$,

\item{(i)} $T(a,a') \and T(b,b') \and T(c,c')$

\item{(ii)} $\forall d\from abc\ T_{abc}^{abc}(d,d)$

\item{(iii)} $\forall d,d'\ (T_{abc}^{a'b'c'}(d,d') \imp
T_{a'b'c'}^{abc}(d',d))$

\item{(iv)} $\forall d,d',d''\ (T_{abc}^{a'b'c'}(d, d') \and
T_{a'b'c'}^{a''b''c''}(d',d'') \imp T_{abc}^{a''b''c''}(d,d''))$

\item{(v)} $\forall d\from abc\ \exists!d'\from a'b'c'\ T(d,d')$

\item{(vi)} $\forall d,d',e,e'\ (T(d,d') \and T(e,e') \imp \C de)$

\item{(vii)} $\forall d,d',e,e'\ (T(d,d') \and T(e,e') \imp (d \apart e \iff d'
\apart e'))$

\item{(viii)} $\forall d,d',e,e',f,f'\ (T(d,d') \and T(e,e') \and T(f,f') \imp
(\B(d,e,f) \iff \B(d',e',f')))$

\item{(ix)} $\forall d,d',e,e',f,f',g,g'\ (T(d,d') \and T(e,e') \and T(f,f')
\and T(g,g') \imp (\T(d,e,f,g) \iff \T(d',e',f',g')))$

\item{(x)} $\forall d,d',e,e',f,f'\ (T(d,d') \and T(e,e') \and T(f,f') \imp
\newline (d,e,f \cl \iff d',e',f' \cl))$

\item{(xi)} $\forall d,d',e,e'\ (T(d,d') \and \C ae \and \C be \and \C ce \imp
\C de)$

\indentedlayout{

\proof

Consider any points $a,b,c,a',b',c',a'',b'',c''$ as stated.

\ind (i), (ii), (iii) and (iv) are immediate.

\medbreak

\ind (v)

\ind Consider any point $d\from abc$.

\iind Since $a,b,c$ are contralinear, theorem~1.5(v) tells us that $a,b,d$ or
$a,c,d$ or $b,c,d$ are contralinear.

\iind Suppose $a,b,d$ are contralinear.

\iiind Thus $d \out ab$,

\iiind so $c \sim_{ab,abc} d \OR c \simapart_{ab,abc} d$.

\iiind Suppose $c \sim_{ab,abc} d$.

\iiiind By theorem~4.15(iv) choose the point $d'$ such that $c'
\sim_{a'b',a'b'c'} d'$ and $\C ad$ and $\C bd$.

\iiiind Then $d' \in a'b'c'$.

\iiiind By theorem~4.86(i) $\C cd$,

\iiiind so $T(d,d')$,

\iiiind so $\exists d'\from a'b'c'\ T(d,d')$.

\iiind This shows that $c \sim_{ab,abc} d \imp \exists d'\from a'b'c'\
T(d,d')$.

\iiind Suppose $c \simapart_{ab,abc} d$.

\iiiind Choose a point $c^*$ such that $c' \simapart_{a'b',a'b'c'} c^*$.

\iiiind By theorem~4.15(iv) choose the point $d'$ such that $c^*
\sim_{a'b',a'b'c'} d'$ and $\C ad$ and $\C bd$.

\iiiind Then $d' \in a'b'c'$ and $c' \simapart_{a'b',a'b'c'} d'$,

\iiiind so by theorem~4.86(ii) $\C cd$,

\iiiind so $T(d,d')$,

\iiiind so $\exists d'\from a'b'c'\ T(d,d')$.

\iiind This shows that $c \simapart_{ab,abc} d \imp \exists d'\from a'b'c'\
T(d,d')$.

\iiind Hence in both cases $\exists d'\from a'b'c'\ T(d,d')$.

\iind This shows that $a,b,d \cl \imp \exists d'\from a'b'c'\
T(d,d')$.

\iind Similarly $a,c,d \cl \imp \exists d'\from a'b'c'\ T(d,d')$,

\iind and $b,c,d \cl \imp \exists d'\from a'b'c'\ T(d,d')$,

\iind Hence in all three cases $\exists d'\from a'b'c'\ T(d,d')$.

\iind To show uniqueness consider any points $d',d''\from a'b'c'$ such that
$T(d,d')$ and $T(d,d'')$.

\iiind Then $\seg{a'}{d'} \cong \seg ad \cong \seg{a'}{d''}$ and $\seg{b'}{d'}
\cong \seg bd \cong \seg{b'}{d''}$ and $\seg{c'}{d'} \cong \seg cd \cong
\seg{c'}{d''}$,

\iiind so since $d' \in a'b'c'$ theorem~4.46(ii) gives $\seg{d'}{d'} \cong
\seg{d'}{d''}$,

\iiind so by theorem~4.4(iv) $d' = d''$.

\iind This shows that $\exists^{\le1} d'\from a'b'c'\ T(d,d')$.

\iind Thus $\exists!d'\from a'b'c'\ T(d,d')$.

\ind This shows that $\forall d\from abc\ \exists!d'\from a'b'c'\ T(d,d')$.

\medbreak

\ind (vi)

\ind Consider any points $d,d',e,e'$ such that $T(d,d')$ and $T(e,e')$.

\iind Since $a,b,c$ are contralinear, theorem~1.5(v) tells us that $a,b,d$ or
$a,c,d$ or $b,c,d$ are contralinear.

\iind Suppose $a,b,d$ are contralinear.

\iiind By the closest-point hypothesis (lsCPH) choose a point $e^* \from ab$
such that $e \apart e^* \imp e \out ab$.

\iiind By theorem~4.15(i) choose a point $e^\dagger \from a'b'$ such that $\seg
a{e^*} \cong \seg{a'}{e^\dagger}$ and $\seg b{e^*} \cong \seg{b'}{e^\dagger}$.

\iiind Since $\C ad$ and $\C bd$, theorem~4.10(iii) gives $\seg d{e^*} \cong
\seg{d'}{e^\dagger}$.

\iiind Since $\C ae$ and $\C be$, theorem~4.10(iii) gives $\seg e{e^*} \cong
\seg{e'}{e^\dagger}$.

\iiind Suppose $\I de$.

\iiiind Then $\seg de \incong \seg d{e^*} \OR \seg{d'}{e^\dagger} \incong
\seg{d'}{e'}$,

\iiiind so $e \apart e^* \OR e^\dagger \apart e'$.

\iiiind But $\seg e{e^*} \cong
\seg{e'}{e^\dagger}$ implies $e \apart e^* \iff e' \apart e^\dagger$,

\iiiind so $e \apart e^*$,

\iiiind so $e \out ab$.

\iiiind Since also $c,d,e \in abc$ and $c,d \out ab$, we have $c \sim_{ab,abc} d
\OR c \simapart_{ab,abc} d$ and $c \sim_{ab,abc} e \OR c \simapart_{ab,abc} e$.

\iiiind Suppose $c \sim_{ab,abc} d$ and $c \sim_{ab,abc} e$.

\iiiiind By theorem~4.86(iv) $c' \sim_{a'b',a'b'c'} d'$ and $c'
\sim_{a'b',a'b'c'} e'$,

\iiiiind so $d \sim_{ab,abc} e$ and $d' \sim_{a'b',a'b'c'} e'$,

\iiiiind so by theorem~4.86(i) $\C de$.

\iiiind This shows that $c \sim_{ab,abc} d \and c \sim_{ab,abc} e \imp \C de$.

\iiiind Suppose $c \simapart_{ab,abc} d$ and $c \simapart_{ab,abc} e$.

\iiiiind By theorem~4.86(v) $c' \simapart_{a'b',a'b'c'} d'$ and $c'
\simapart_{a'b',a'b'c'} e'$,

\iiiiind so $d \sim_{ab,abc} e$ and $d' \sim_{a'b',a'b'c'} e'$,

\iiiiind so by theorem~4.86(i) $\C de$.

\iiiind This shows that $c \simapart_{ab,abc} d \and c \simapart_{ab,abc} e
\imp \C de$.

\iiiind Suppose $c \sim_{ab,abc} d$ and $c \simapart_{ab,abc} e$.

\iiiiind By theorem~4.86(iv,v) $c' \sim_{a'b',a'b'c'} d'$ and $c'
\simapart_{a'b',a'b'c'} e'$,

\iiiiind so $d \simapart_{ab,abc} e$ and $d' \simapart_{a'b',a'b'c'} e'$,

\iiiiind so by theorem~4.86(ii) $\C de$.

\iiiind This shows that $c \sim_{ab,abc} d \and c \simapart_{ab,abc} e \imp
\C de$.

\iiiind Suppose $c \simapart_{ab,abc} d$ and $c \sim_{ab,abc} e$.

\iiiiind By theorem~4.86(v,iv) $c' \simapart_{a'b',a'b'c'} d'$ and $c'
\sim_{a'b',a'b'c'} e'$,

\iiiiind so $d \simapart_{ab,abc} e$ and $d' \simapart_{a'b',a'b'c'} e'$,

\iiiiind so by theorem~4.86(ii) $\C de$.

\iiiind This shows that $c \simapart_{ab,abc} d \and c \sim_{ab,abc} e \imp
\C de$.

\iiiind Thus in all four cases $\C de$.

\iiiind contrary to hypothesis.

\iiind This shows that $\C de$.

\iind This shows that $a,b,d \cl \imp \C de$.

\iind Similarly $a,c,d \cl \imp \C de$,

\iind and $b,c,d \cl \imp \C de$.

\iind Thus in all three cases $\C de$.

\ind This shows that $\forall d,d',e,e'\ (T(d,d') \and T(e,e') \imp \C de)$.

\medbreak

\ind (vii) follows directly from part~(vi), using theorem~4.4(v).

\medbreak

\ind (viii)

\ind Consider any points $d,d',e,e',f,f'$ such that $T(d,d')$ and $T(e,e')$ and
$T(f,f')$.

\iind Then $d,e,f \in abc$ and $d',e',f' \in a'b'c'$.

\iind By part~(vi) $\C de$ and $\C df$ and $\C ef$.

\iind Theorem~4.7(v) (addition of line segments) gives $\B(d,e,f) \imp
\B(d',e',f')$

\iind and $\B(d',e',f') \imp \B(d,e,f)$.

\ind This shows that $\forall d,d',e,e',f,f'\ (T(d,d') \and T(e,e') \and T(f,f')
\imp (\B(d,e,f) \iff \B(d',e',f')))$.

\medbreak

\ind (ix)

\ind Consider any points $d,d',e,e',f,f',g,g'$ such that $T(d,d')$ and $T(e,e')$
and $T(f,f')$ and $T(g,g')$.

\iind Then $d,e,f,g \in abc$ and $d',e',f',g' \in a'b'c'$.

\iind Suppose $\T(d,e,f,g)$.

\iiind Choose points $h,i$ such that $\B_4(h,d,e,i)$ and $\B_4(h,f,g,i)$.

\iiind Then $h,i \in de \liesin abc$.

\iiind By part~(v) choose the points $h',i' \from a'b'c'$ such that $T(h,h')$
and $T(i,i')$.

\iiind Then by part~(viii) $\B_4(h',d',e',i')$ and $\B_4(h',f',g',i')$,

\iiind so $\T(d',e',f',g')$.

\iind This shows that $\T(d,e,f,g) \imp \T(d',e',f',g')$.

\iind The converse is similar.

\ind This shows that $\forall d,d',e,e',f,f',g,g'\ (T(d,d') \and T(e,e') \and
T(f,f') \and T(g,g') \imp (\T(d,e,f,g) \iff \T(d',e',f',g')))$.

\medbreak

\ind (x)

\ind Consider any points $d,d',e,e',f,f'$ such that $T(d,d')$ and $T(e,e')$ and
$T(f,f')$.

\iind Then $d,e,f \in abc$ and $d',e',f' \in a'b'c'$.

\iind By part~(vi) $\C de$ and $\C df$ and $\C ef$.

\iind Theorem~4.16 gives $d,e,f \cl \imp d',e',f' \cl$

\iind and $d',e',f' \cl \imp d,e,f \cl$.

\ind This shows that $\forall d,d',e,e',f,f'\ (T(d,d') \and T(e,e') \and T(f,f')
\imp \newline (d,e,f \cl \iff d',e',f' \cl))$.

\medbreak

\ind (xi)

\ind Consider any points $d,d',e,e'$ such that $T(d,d')$ and $\C ae$ and $\C be$
and $\C ce$.

\iind Then $d,e \in abc$ and $d',e' \in a'b'c'$.

\iind Since $a,b,c$ are contralinear, theorem~1.5(v) tells us that $a,b,d$ or
$a,c,d$ or $b,c,d$ are contralinear.

\iind Suppose $a,b,d$ are contralinear.

\iiind By theorem~4.16 $a',b',d'$ are contralinear.

\iiind Choose a point $c^*$ such that $\B(c^*,a,c)$.

\iiind Then $c^* \in ac \liesin abc$.

\iiind We have $c \out ab$, so by theorem~2.17(viii) $c \simapart_{ab,abc} c^*$,

\iiind so $d \simapart_{ab,abc} c \OR d \simapart_{ab,abc} c^*$.

\iiind Suppose $d \simapart_{ab,abc} c$.

\iiiind Choose a point $f \from ab$ such that $\B(d,f,c)$.

\iiiind Then $f \in ab \liesin abc$,

\iiiind so by part~(v) choose the point $f'$ such that $T(f,f')$.

\iiiind Then, by part~(x) and part~(viii), $f' \in a'b'$ and $\B(d',f',c')$.

\iiiind Since $\C ae$ and $\C be$, theorem~4.10(iii) gives $\C fe$,

\iiiind and then, since $\C ce$, likewise $\C de$.

\iiind This shows that $d \simapart_{ab,abc} c \imp \C de$.

\iiind Suppose $d \simapart_{ab,abc} c^*$.

\iiiind By part~(v) choose the point $c^\dagger$ such that
$T(c^*,c^\dagger)$.

\iiiind By part~(viii) $\B(c^\dagger,a',c')$.

\iiiind Choose a point $f \from ab$ such that $\B(d,f,c^*)$.

\iiiind Then $f \in ab \liesin abc$,

\iiiind so by part~(v) choose the point $f'$ such that $T(f,f')$.

\iiiind Then, by part~(x) and part~(viii), $f' \in a'b'$ and
$\B(d',f',c^\dagger)$.

\iiiind Since $\C ae$ and $\C be$, theorem~4.10(iii) gives $\C fe$,

\iiiind and, since $\C ae$ and $\C ce$, likewise $\seg{c^*}e \cong
\seg{c^\dagger}{e'}$,

\iiiind and hence $\C de$.

\iiind This shows that $d \simapart_{ab,abc} c^* \imp \C de$.

\iiind Thus in both cases $\C de$.

\iind This shows that $a,b,d \cl \imp \C de$.

\iind Similarly, $a,c,d \cl \imp \C de$,

\iind and $b,c,d \cl \imp \C de$.

\iind Hence in all three cases $\C de$.

\ind This shows that $\forall d,d',e,e'\ (T(d,d') \and \C ae \and \C be \and \C
ce \imp \C de)$.

This proves the theorem. \qed }

\defn For any contralinear points $a,b,c$ and any contralinear points
$a',b',c'$ such that $\triangle abc \cong \triangle{a'}{b'}{c'}$, define a
binary relation $T_{abc}^{a'b'c'}$ between lines $l$ and $l'$ by the equivalent
conditions,
$$\eqalignno{
T_{abc}^{a'b'c'}(l,l')
&\iff \exists^\# d,e\from l\ \exists^\# d',e'\from
l'\ (T_{abc}^{a'b'c'}(d,d') \and T_{abc}^{a'b'c'}(e,e')) & \text{(a)} \cr
&\iff l \liesin abc \and l' \liesin a'b'c' \and \forall f\from l\ \exists
f'\from l'\ T_{abc}^{a'b'c'}(f,f') & \text{(b)} \cr
&\iff l \liesin abc \and l' \liesin a'b'c' \and \forall f,f'\
(T_{abc}^{a'b'c'}(f,f') \imp (f \out l \iff f' \out l')).
& \text{(c)}
}$$

\theorem 4.88. For any contralinear points $a,b,c$ and any contralinear points
$a',b',c'$ such that $\triangle abc \cong \triangle{a'}{b'}{c'}$, defining $T
\equiv T_{abc}^{a'b'c'}$,

\item{(i)} the three conditions for $T(l,l')$ are equivalent,

\item{(ii)} $\forall l \liesin abc\ \exists! l' \liesin a'b'c'\
T(l,l')$,

\item{(iii)} $\forall l,l'\ (T_{abc}^{a'b'c'}(l,l') \iff
T_{a'b'c'}^{abc}(l',l))$,

\item{(iv)} $\forall l,m,l',m'\ (T(l,l') \and
T(m,m') \imp (l \apart m \iff l' \apart m'))$,

\item{(v)} $\forall l,l'\ \forall d,e,d',e'\ (T(l,l') \and
T(d,d') \and T(e,e') \imp (d \simapart_{l,abc} e \iff d' \simapart_{l',a'b'c'}
e'))$,

\item{(vi)} $\forall l,l'\ \forall d,e,d',e'\ (T(l,l') \and
T(d,d') \and T(e,e') \imp (d \sim_{l,abc} e \iff d' \sim_{l',a'b'c'} e'))$,

\item{(vii)} $\forall l,l',m,m'\ \forall d,d'\ (T(l,l') \and T(m,m') \and
T(d,d') \imp (l \perp_d m \iff l' \perp_{d'} m'))$,

\item{(viii)} $\forall l,l',m,m'\ (T(l,l') \and T(m,m') \imp (l \parallel m
\iff l' \parallel m'))$.

\indentedlayout{

\proof

Consider any contralinear points $a,b,c$ and any contralinear points $a',b',c'$
such that $\triangle abc \cong \triangle{a'}{b'}{c'}$.

\ind (i)

\ind Consider any lines $l,l'$.

\iind Assume condition~(a).

\iiind Choose separate points $d,e\from l$ and separate points $d',e'\from l'$
such that $T(d,d')$ and $T(e,e')$.

\iiind Then $d,e \in abc$ and $d',e' \in a'b'c'$, so $l=de \liesin abc$ and
$l'=d'e' \liesin a'b'c'$.

\iiind Consider any points $f,f'$ such that $T(f,f')$.

\iiiind By theorem~4.87(x), $f \out l \iff d,e,f \cl \iff d',e',f' \cl \iff f'
\out l'$,

\iiind This shows that $\forall f,f'\ (T(f,f') \imp (f \out l
\iff f' \out l'))$, i.e., condition~(c).

\iind This shows that condition~(a) implies condition~(c).

\iind Assume condition~(c).

\iiind Consider any point $f\from l$.

\iiiind Then $f \in l \liesin abc$,

\iiiind so by theorem~4.87(v) choose the point $f' \from a'b'c'$ such that
$T(f,f')$.

\iiiind By condition~(c), $f' \in l'$.

\iiiind Thus $\exists f'\from l'\ T(f,f')$.

\iiind This shows that $\forall f\from l\
\exists f'\from l'\ T(f,f')$, i.e., condition~(b).

\iind This shows that condition~(c) implies condition~(b).

\iind Assume condition~(b).

\iiind Choose separate points $d,e\from l$.

\iiind By condition~(b) choose points $d',e'\from l'$ such that
$T(d,d')$ and $T(e,e')$.

\iiind By theorem~4.87(vii) $d' \apart e'$.

\iiind Thus $\exists^\# d,e\from l\ \exists^\# d',e'\from l'\
(T(d,d') \and T(e,e'))$, i.e., condition~(a).

\iind This shows that condition~(b) implies condition~(a).

\ind This shows the equivalence of the three conditions.

\medbreak

\ind (ii)

\ind Consider any line $l \liesin abc$.

\iind Choose separate points $d,e\from l$.

\iind By theorem~4.87(v) choose the points $d',e'\from a'b'c'$ such that
$T(d,d')$ and $T(e,e')$.

\iind By theorem~4.87(vii) $d' \apart e'$ and $d'e' \liesin a'b'c'$,

\iind so by condition~(a) $T(l,d'e')$.

\iind Thus $\exists l' \liesin a'b'c'\ T(l,l')$.

\iind To show uniqueness consider any lines $l',l'' \liesin a'b'c'$ such that
$T(l,l')$ and $T(l,l'')$.

\iiind By condition~(c), $d',e' \in l',l''$,

\iiind so $l'=l''$.

\iind This shows that $\exists^{\le1} l' \liesin a'b'c'\ T(l,l')$.

\iind Thus $\exists! l' \liesin a'b'c'\ T(l,l')$.

\ind This shows that $\forall l \liesin abc\ \exists! l' \liesin a'b'c'\
T(l,l')$.

\medbreak

\ind (iii) is immediate, using condition~(a) or (c) and theorem~4.87(iii).

\medbreak

\ind (iv)

\ind Consider any lines $l,m,l',m'$ such that
$T(l,l')$ and $T(m,m')$.

\iind Choose separate points $d,e\from l$ and separate points $d',e'\from l'$
such that $T(d,d')$ and $T(e,e')$.

\iind Then, by theorem~1.3(i) and condition~(c),
$l \apart m \iff {d;e \out m} \iff {d';e' \out m'} \iff {l' \apart m'}$.

\ind This shows that $\forall l,m,l',m'\ (T(l,l') \and
T(m,m') \imp (l \apart m \iff {l' \apart m'}))$.

\medbreak

\ind (v)

\ind Consider any lines $l,l'$ and any points $d,e,d',e'$ such that
$T(l,l')$ and $T(d,d')$ and $T(e,e')$.

\iind Then $l \liesin abc$ and $l' \liesin a'b'c'$ and $d,e \in abc$ and
$d',e' \in a'b'c'$.

\iind Suppose $d \simapart_{l,abc} e$.

\iiind Then $d,e \out l$,

\iiind so $d',e' \out l'$.

\iiind Choose a point $f \from l$ such that $\B(d,f,e)$.

\iiind Since $T(l,l')$ choose a point $f' \from l'$ such that
$T(f,f')$.

\iiind By theorem~4.87(viii) $\B(d',f',e')$.

\iiind Thus $d' \simapart_{l',a'b'c'} e'$.

\iind This shows that $d \simapart_{l,abc} e \imp
d' \simapart_{l',a'b'c'} e'$.

\iind The converse is similar, using part~(iii).

\ind This shows that $\forall l,l'\ \forall d,e,d',e'\ (T(l,l')
\and T(d,d') \and T(e,e') \imp (d
\simapart_{l,abc} e \iff d' \simapart_{l',a'b'c'} e'))$.

\medbreak

\ind (vi)

\ind Consider any lines $l,l'$ and any points $d,e,d',e'$ such that
$T(l,l')$ and $T(d,d')$ and $T(e,e')$.

\iind Then $l \liesin abc$ and $l' \liesin a'b'c'$ and $d,e \in abc$ and
$d',e' \in a'b'c'$.

\iind Suppose $d \sim_{l,abc} e$.

\iiind Then $d,e \out l$,

\iiind so $d',e' \out l'$.

\iiind so $d' \sim_{l',a'b'c'} e' \OR d' \simapart_{l',a'b'c'} e'$.

\iiind But by part~(v) $d' \simapart_{l',a'b'c'} e' \imp
d \simapart_{l,abc} e$.

\iiind So in fact $d' \sim_{l',a'b'c'} e'$.

\iind This shows that $d \sim_{l,abc} e \imp d' \sim_{l',a'b'c'} e'$.

\iind The converse is similar.

\ind This shows that $\forall l,l'\ \forall d,e,d',e'\ (T(l,l')
\and T(d,d') \and T(e,e') \imp (d \sim_{l,abc} e
\iff d' \sim_{l',a'b'c'} e'))$.

\medbreak

\ind (vii)

\ind Consider any lines $l,l',m,m'$ and any points $d,d'$ such that $T(l,l')$
and $T(m,m')$ and $T(d,d')$.

\iind Choose $e\from l$ such that $d \apart e$, and choose $f \from m$ such
that $d \apart f$.

\iind Then $d \in abc$ and $e \in l \liesin abc$ and $f \in m \liesin abc$.

\iind By theorem~4.87(v) choose the points $e',f' \from a'b'c'$ such that
$T(e,e')$ and $T(f,f')$.

\iind By theorem~4.87(vii) $d' \apart e',f'$.

\iind By theorem~4.87(vi) $\C de$ and $\C ef$ and $\C fd$,

\iind i.e., $\triangle def \cong \triangle{d'}{e'}{f'}$,

\iind so by theorem~4.24 (side-side-side) $\angle edf \cong
\angle{e'}{d'}{f'}$,

\iind and also $d \in l,m \iff d' \in l',m'$,

\iind so $l \perp_d m \iff (d \in l,m \and \angle edf \isright)
\iff (d' \in l',m' \and \angle{e'}{d'}{f'} \isright) \iff
l' \perp_{d'} m'$.

\ind This shows that $\forall l,l',m,m'\ \forall d,d'\ (T(l,l') \and T(m,m')
\and T(d,d') \imp (l \perp_d m \iff l' \perp_{d'} m'))$.

\medbreak

\ind (viii)

\ind Consider any lines $l,l',m,m'$ such that $T(l,l')$ and $T(m,m')$.

\iind We have $l,m \liesin abc$ and $l',m' \liesin a'b'c'$.

\iind Suppose $l' \parallel m'$.

\iiind Consider any points $d\from l$ and $e\from m$.

\iiiind Choose the points $d',e'$ such that $T(d,d')$ and $T(e,e')$.

\iiiind Then $d' \in l'$ and $e' \in m'$,

\iiiind so $d' \apart e'$,

\iiiind so $d \apart e$.

\iiind This shows that $\forall d\from l\ \forall e\from m\ d \apart e$.

\iiind Thus $l \parallel m$.

\iind This shows that $l' \parallel m' \imp l \parallel m$.

\iind The converse is similar, with $T^{abc}_{a'b'c'}$ in place of
$T^{a'b'c'}_{abc}$.

\ind This shows that $\forall l,l',m,m'\ (T(l,l') \and T(m,m') \imp (l \parallel
m \iff l' \parallel m'))$.

This proves the theorem. \qed }

\subhead{4.9. Transporting a point in three-dimensional space}
This section deals with isometries of the entire three-dimensional space to
itself.

\notation For any points $a,b,c,d,a',b',c',d'$, we write $\cfour
abcd{a'}{b'}{c'}{d'}$ as an abbreviation for $$ \C ab \and \C ac \and \C ad \and
\C bc \and \C bd \and \C cd. $$

\medbreak\f
If $a,b,c,d$ are contraplanar points, and so are $a',b',c',d'$, with $\cfour
abcd{a'}{b'}{c'}{d'}$, then there is a unique isometry of 3D space mapping
$a,b,c,d$ to $a',b',c',d'$, respectively. We shall express this by means of a
binary relation $T_{abcd}^{a'b'c'd'}$ between points.

\theorem 4.89. $\forall^{cl} a,b,c\ \forall^{cl} a',b',c'\ \forall d,d'\ (\cfour
abcd{a'}{b'}{c'}{d'} \and d \out abc \imp d' \out a'b'c')$

\indentedlayout{

\proof

Consider any contralinear points $a,b,c$, any contralinear points $a',b',c'$,
and any points $d,d'$, such that $\cfour abcd{a'}{b'}{c'}{d'}$ and $d \out abc$.

\ind By the closest-point hypothesis (psCPH) choose a point $d^\dagger\from
a'b'c'$ such that $d' \apart d^\dagger \imp d' \out a'b'c'$.

\ind By theorem~4.87(v) choose the point $d^*$ such that
$T_{a'b'c'}^{abc}(d^\dagger, d^*)$.

\ind Then $d^* \in abc$,

\ind and by theorem~4.87(xi) $\seg{d^\dagger}{d'} \cong \seg{d^*}d$.

\ind Since $d^* \in abc$ and $d \out abc$, we have $d^* \apart d$,

\ind so by theorem~4.4(v) $d^\dagger \apart d'$,

\ind so $d' \out a'b'c'$.

This shows that $\forall^{cl} a,b,c \ \forall^{cl} a',b',c'\ \forall d,d'\
(\cfour abcd{a'}{b'}{c'}{d'} \and d \out abc \imp d' \out a'b'c')$. \qed }

\theorem 4.90. For any points $a,b,c,d,e,a',b',c',d',e'$ such that $a,b,c$ and
$a',b',c'$ are contralinear and $\triangle abc \cong \triangle{a'}{b'}{c'}$ and
$\C ad$ and $\C bd$ and $\C cd$ and $\C ae$ and $\C be$ and $\C ce$,

\item{(i)} $d \sim_{abc} e \and d' \sim_{a'b'c'} e' \imp \C de$

\item{(ii)} $d \simapart_{abc} e \and d' \simapart_{a'b'c'} e' \imp \C de$

\item{(iii)} $d \simapart_{abc} e \and d' \sim_{a'b'c'} e' \imp \l de$

\item{(iv)} $d \sim_{abc} e \and \C de \imp d' \sim_{a'b'c'} e'$

\item{(v)} $d \simapart_{abc} e \and \C de \imp d' \simapart_{a'b'c'} e'$

\indentedlayout{

\proof

Consider any points $a,b,c,d,e,a',b',c',d',e'$ as stated.

\ind I shall prove (ii) before (i).

\ind (ii)

\ind Suppose $d \simapart_{abc} e$ and $d' \simapart_{a'b'c'} e'$.

\iind Choose a point $f \from abc$ such that $\B(d,f,e)$.

\iind By theorem~4.87(v) choose the point $f' \from a'b'c'$ such that
$T_{abc}^{a'b'c'}(f,f')$.

\iind Then by theorem~4.87(xi) $\C fd$ and $\C fe$.

\iind Because $\B(d,f,e)$, theorem~2.40(ix) gives $f \in \seg de$,

\iind so, by theorem~4.7(i) (addition of line segments), $\seg de \longereq
\seg{d'}{e'}$.

\iind Similarly, $\seg{d'}{e'} \longereq \seg de$.

\iind Hence $\C de$.

\ind This shows that $d \simapart_{abc} e \and d' \simapart_{a'b'c'} e' \imp \C
de$.

\medbreak

\ind (i)

\ind Suppose $d \sim_{abc} e$ and $d' \sim_{a'b'c'} e'$.

\iind Then $d \out abc$ and $d' \out a'b'c'$.

\iind By theorem~4.54 choose the point $d^*$ such that $d \apart d^*$ and $abc$
is the mediator of $d$ and $d^*$,

\iind and choose the point $d^\dagger$ such that $d' \apart d^\dagger$ and
$a'b'c'$ is the mediator of $d'$ and $d^\dagger$.

\iind Thus $\seg a{d^*} \cong \seg ad \cong \seg{a'}{d'} \cong
\seg{a'}{d^\dagger}$ and $\seg b{d^*} \cong \seg bd \cong \seg{b'}{d'} \cong
\seg{b'}{d^\dagger}$ and $\seg c{d^*} \cong \seg cd \cong \seg{c'}{d'} \cong
\seg{c'}{d^\dagger}$.

\iind By theorem~4.38(ii) choose the midpoint $d_0$ of $d$ and $d^*$.

\iind Thus $\seg d{d_0} \cong \seg{d^*}{d_0}$, giving $d_0 \in abc$,

\iind and, by theorem~4.38(i), $\B(d,d_0,d^*)$.

\iind By theorem~4.87(v) choose the point $d_0'$ such that
$T_{abc}^{a'b'c'}(d_0,d_0')$.

\iind Then $d_0' \in a'b'c'$,

\iind and, by theorem~4.87(xi), $\C{d_0}d$ and $\seg{d_0}{d^*} \cong
\seg{d_0'}{d^\dagger}$ and $\seg{d_0}e \cong \seg{d_0'}{e'}$.

\iind By theorem~4.54(v) $d^* \simapart_{abc} d \sim_{abc} e$ and $d^\dagger
\simapart_{a'b'c'} d' \sim_{a'b'c'} e'$,

\iind so by part~(ii) $\seg{d^*}d \cong \seg{d^\dagger}{d'}$ and $\seg{d^*}e
\cong \seg{d^\dagger}{e'}$,

\iind so, by theorem~4.7(v) (addition of line segments),
$\B(d',d_0',d^\dagger)$,

\iind hence, since $\seg{d_0}e \cong \seg{d_0'}{e'}$ and $\seg{d^*}e \cong
\seg{d^\dagger}{e'}$, theorem~4.10(iii) gives $\C de$.

\ind This shows that $d \sim_{abc} e \and d' \sim_{a'b'c'} e' \imp \C de$.

\medbreak

\ind (iii)

\ind Suppose $d \simapart_{abc} e$ and $d' \sim_{a'b'c'} e'$.

\iind Choose a point $f \from abc$ such that $\B(d,f,e)$.

\iind Now, $e \out abc$,

\iind so by theorem~4.54 choose the point $e^*$ such that $e \apart e^*$ and
$abc$ is the mediator of $e$ and $e^*$.

\iind By theorem~4.47(ii) $e^* \simapart_{abc} e \simapart_{abc} d$.

\iind Also, $\seg a{e^*} \cong \seg ae \cong \seg{a'}{e'}$ and $\seg b{e^*}
\cong \seg be \cong \seg{b'}{e'}$ and $\seg c{e^*}
\cong \seg ce \cong \seg{c'}{e'}$,

\iind so by part~(i) (applied to $e^*$ in place of $e$) $\seg d{e^*} \cong
\seg{d'}{e'}$.

\iind Axiom~4.7 gives $\seg ee \shorter \seg e{e^*} \imp \seg fe \shorter \seg
f{e^*} \OR \seg de \longer \seg d{e^*}$.

\iind Now, since $e \apart e^*$, theorem~4.4(iv) gives $\seg ee \shorter \seg
e{e^*}$,

\iind whereas $f \in abc$ implies $\seg fe \cong \seg f{e^*}$,

\iind so we conclude that $\seg de \longer \seg d{e^*} \cong \seg{d'}{e'}$.

\ind This shows that $d \simapart_{abc} e \and d' \sim_{a'b'c'} e' \imp \l de$.

\medbreak

\ind (iv)

\ind Suppose $d \sim_{abc} e$ and $\C de$.

\iind Then $d,e \out abc$,

\iind so by theorem~4.89 $d',e' \out a'b'c'$,

\iind so $d' \sim_{a'b'c'} e' \OR d' \simapart_{a'b'c'} e'$.

\iind If $d' \simapart_{a'b'c'} e'$ then by part~(iii) $\s de$, contrary to
hypothesis,

\iind so $d' \sim_{a'b'c'} e'$.

\ind This shows that $d \sim_{abc} e \and \C de \imp d' \sim_{a'b'c'} e'$.

\medbreak

\ind (v) is proved just like (iv), with $\sim_{abc}$ and $\simapart_{abc}$
swapped and $\shorter$ replaced by $\longer$.

This proves the theorem. \qed }

\theorem 4.91. $\forall^\text{cp} a,b,c,d\ \forall^\text{cp} a',b',c',e'\
(\triangle abc \cong \triangle{a'}{b'}{c'} \imp \exists!d'\ (d'
\simapart_{a'b'c'} e' \and \cfour abcd{a'}{b'}{c'}{d'}))$

\indentedlayout{

\proof

Consider any contraplanar points $a,b,c,d$ and any contraplanar points
$a',b',c',e'$ such that $\triangle abc \cong \triangle{a'}{b'}{c'}$.

\ind Then $d \out abc$,

\ind so by theorem~4.52 choose the point $d_0 \apart d$ such that $abc
\perp_{d_0} dd_0$.

\ind Thus $d_0 \in abc$.

\ind By theorem~4.87(v) choose the point $d_0'$ such that
$T_{abc}^{a'b'c'}(d_0,d_0')$.

\ind Thus $d_0' \in a'b'c'$ and $\C a{d_0}$ and $\C b{d_0}$ and $\C c{d_0}$.

\ind By theorem~4.53 choose the line $l'$ such that $a'b'c' \perp_{d_0'} l'$.

\ind Choose a point $f' \from l'$ such that $f' \apart d_0'$.

\ind By axiom~4.2 choose a point $d_1'$ such that $\B(f',d_0',d_1')$ and
$\seg{d_0}d \cong \seg{d_0'}{d_1'}$,

\ind and a point $d_2'$ such that $\B(d_1',d_0',d_2')$ and $\seg{d_0}d \cong
\seg{d_0'}{d_2'}$.

\ind Then $d_1' \in f'd_0' = l'$ and $d_2' \in d_1'd_0' = l'$.

\ind By theorem~4.49(ii) $a'b'c' \meets_{d_0'} l'$,

\ind so $d_1',d_2' \out a'b'c'$,

\ind so $d_1' \simapart_{a'b'c'} d_2'$.

\ind Also, $e' \out a'b'c'$, so $d_1';d_2' \simapart_{a'b'c'} e'$,

\ind so choose a point $d'$ as $d_1'$ or $d_2'$ such that $d'
\simapart_{a'b'c'} e'$.

\ind Then $d' \in l'$ and $d_0 \apart d'$ and $\C{d_0}d$.

\ind Since $\C a{d_0}$ and $\C{d_0}d$ theorem~4.51(vi) gives $\C ad$.

\ind Similarly $\C bd$ and $\C cd$.

\ind Hence $\cfour abcd{a'}{b'}{c'}{d'}$.

\ind Thus $\exists d'\ (d' \simapart_{a'b'c'} e' \and \cfour
abcd{a'}{b'}{c'}{d'})$.

\ind To show uniqueness consider any points $d',d''$ such that $d',d''
\simapart_{a'b'c'} e'$ and $\cfour abcd{a'}{b'}{c'}{d'}$ and $\cfour
abcd{a'}{b'}{c'}{d''}$.

\iind Then $d \sim_{abc}d $ and $d' \sim_{a'b'c'} d''$ and
$\seg ad \cong \seg{a'}{d'}, \seg{a'}{d''}$ and $\seg bd \cong \seg{b'}{d'},
\seg{b'}{d''}$ and $\seg cd \cong \seg{c'}{d'}, \seg{c'}{d''}$,

\iind so by theorem~4.90(i) $\seg dd \cong \seg{d'}{d''}$,

\iind so by theorem~4.4(iv) $d' = d''$.

\ind This shows that $\exists^{\le1} d'\ (d' \simapart_{a'b'c'} e' \and \cfour
abcd{a'}{b'}{c'}{d'})$.

\ind Thus $\exists!d'\ (d' \simapart_{a'b'c'} e' \and \cfour
abcd{a'}{b'}{c'}{d'})$.

This shows that $\forall^\text{cp} a,b,c,d\ \forall^\text{cp} a',b',c',e'\
(\triangle abc \cong \triangle{a'}{b'}{c'} \imp \exists!d'\ (d'
\simapart_{a'b'c'} e' \and \cfour abcd{a'}{b'}{c'}{d'}))$. \qed }

\defn For any contraplanar points $a,b,c,d$ and any contraplanar points
$a',b',c',d'$ such that $\cfour abcd{a'}{b'}{c'}{d'}$, define a binary relation
$T_{abcd}^{a'b'c'd'}$ between points $e,e'$ by
$$ T_{abcd}^{a'b'c',d'}(e,e') \quad\text{iff}\quad \C ae \and \C be \and
\C ce \and \C de. $$

\theorem 4.92. For any contraplanar points $a,b,c,d$ and any contraplanar points
$a',b',c',d'$ such that $\cfour abcd{a'}{b'}{c'}{d'}$ (and, in the case of (iv),
any contraplanar points $a'',b'',c'',d''$ such that
$\cfour{a'}{b'}{c'}{d'}{a''}{b''}{c''}{d''}$), defining $T \equiv
T_{abcd}^{a'b'c'd'}$,

\item{(i)} $T(a,a') \and T(b,b') \and T(c,c') \and T(d,d')$

\item{(ii)} $\forall e\ T_{abcd}^{abcd}(e,e)$

\item{(iii)} $\forall e,e'\ (T_{abcd}^{a'b'c'd'}(e,e') \imp
T_{a'b'c'd'}^{abcd}(e',e))$

\item{(iv)} $\forall e,e',e''\ (T_{abcd}^{a'b'c'd'}(e, e') \and
T_{a'b'c'd'}^{a''b''c''d''}(e',e'') \imp T_{abcd}^{a''b''c''d''}(e,e''))$

\item{(v)} $\forall e\ \exists!e'\ T(e,e')$

\item{(vi)} $\forall e,e',f,f'\ (T(e,e') \and T(f,f') \imp \C ef)$

\item{(vii)} $\forall e,e',f,f'\ (T(e,e') \and T(f,f') \imp (e \apart f \iff e'
\apart f'))$

\item{(viii)} $\forall e,e',f,f',g,g'\ (T(e,e') \and T(f,f') \and T(g,g') \imp
(\B(e,f,g) \iff \B(e',f',g')))$

\item{(ix)} $\forall e,e',f,f',g,g'\ (T(e,e') \and T(f,f') \and T(g,g') \imp
\newline (e,f,g \cl \iff e',f',g' \cl))$

\item{(x)} $\forall e,e',f,f',g,g',h,h'\ (T(e,e') \and T(f,f') \and T(g,g')
\and T(h,h') \imp \newline (e,f,g,h \cp \iff e',f',g',h' \cp))$

\indentedlayout{

\proof

Consider any points $a,b,c,d,a',b',c',d',a'',b'',c'',d''$ as stated.

\ind (i), (ii), (iii) and (iv) are immediate.

\medbreak

\ind (v)

\ind Consider any point $e$.

\iind By theorem~1.15(v) $a,b,c,e$ or $a,b,d,e$ or $a,c,d,e$ or $b,c,d,e$ are
contraplanar.

\iind Suppose $a,b,c,e$ are contraplanar.

\iiind Thus $d,e \out abc$,

\iiind so $d \simapart_{abc} e \OR d \sim_{abc} e$.

\iiind Suppose $d \simapart_{abc} e$.

\iiiind By theorem~4.91 choose the point $e'$ such that $d' \simapart_{a'b'c'}
e'$ and $\cfour abce{a'}{b'}{c'}{e'}$.

\iiiind By theorem~4.90(ii) $\C de$,

\iiiind so $T(e,e')$,

\iiiind so $\exists e'\ T(e,e')$.

\iiind This shows that $d \simapart_{abc} e \imp \exists e'\ T(e,e')$.

\iiind Suppose $d \sim_{abc} e$.

\iiiind Since $d' \out a'b'c'$, by theorem~2.14(i) choose a point $d^*$ such
that $d' \simapart_{a'b'c'} d^*$.

\iiiind By theorem~4.91 choose the point $e'$ such that $d^* \simapart_{a'b'c'}
e'$ and $\cfour abce{a'}{b'}{c'}{e'}$.

\iiiind Then $d' \simapart_{a'b'c'} d^* \simapart_{a'b'c'} e'$,

\iiiind so by theorem~4.90(i) $\C de$,

\iiiind so $T(e,e')$,

\iiiind so $\exists e'\ T(e,e')$.

\iiind This shows that $d \sim_{abc} e \imp \exists e'\ T(e,e')$.

\iiind Thus in each case $\exists e'\ T(e,e')$.

\iind This shows that $a,b,c,e \cp \imp \exists e'\ T(e,e')$.

\iind Similarly the other cases, $a,b,d,e \cp$, $a,c,d,e \cp$ and $b,c,d,e
\cp$, each imply $\exists e'\ T(e,e')$.

\iind Hence in all four cases $\exists e'\ T(e,e')$.

\iind To show uniqueness consider any points $e',e''$ such that $T(e,e')$ and
$T(e,e'')$.

\iiind Then $\seg{a'}{e'} \cong \seg ae \cong \seg{a'}{e''}$ and
$\seg{b'}{e'} \cong \seg be \cong \seg{b'}{e''}$ and $\seg{c'}{e'} \cong \seg ce
\cong \seg{c'}{e''}$ and $\seg{d'}{e'} \cong \seg de \cong \seg{d'}{e''}$,

\iiind so by theorem~4.46(iii) $\seg{e'}{e'} \cong \seg{e'}{e''}$,

\iiind so by theorem~4.4(iv) $e'=e''$.

\iind This shows that $\exists^{\le1} e'\ T(e,e')$.

\iind Thus $\exists!e'\ T(e,e')$.

\ind This shows that $\forall e\ \exists!e'\ T(e,e')$.

\medbreak

\ind (vi)

\ind Consider any points $e,e',f,f'$ such that $T(e,e')$ and $T(f,f')$.

\iind By theorem~1.15(v) $a,b,c,e$ or $a,b,d,e$ or $a,c,d,e$ or $b,c,d,e$ are
contraplanar.

\iind Suppose $a,b,c,e$ are contraplanar.

\iiind Thus $a,b,c$ are contralinear and $e \out abc$.

\iiind By the closest-point hypothesis (psCPH) choose a point $f^* \from abc$
such that $f \apart f^* \imp f \out abc$.

\iiind By theorem~4.87(v) choose the point $f^\dagger$ such that
$T_{abc}^{a'b'c'}(f^*,f^\dagger)$.

\iiind By theorem~4.87(xi) $\seg e{f^*} \cong \seg{e'}{f^\dagger}$ and
$\seg f{f^*} \cong \seg{f'}{f^\dagger}$.

\iiind Suppose $\I ef$.

\iiiind Then $\seg ef \incong \seg e{f^*} \OR \seg{e'}{f^\dagger} \incong
\seg{e'}{f'}$,

\iiiind so $f \apart f^* \OR f^\dagger \apart f'$.

\iiiind But, since $\seg f{f^*} \cong \seg{f'}{f^\dagger}$, theorem~4.4(v)
gives $f \apart f^* \iff f' \apart f^\dagger$.

\iiiind So $f \apart f^*$,

\iiiind so $f \out abc$.

\iiiind Since also $d,e \out abc$, we have $d \sim_{abc} e \OR d \simapart_{abc}
e$ and $d \sim_{abc} f \OR d \simapart_{abc} f$.

\iiiind Suppose $d \sim_{abc} e$ and $d \sim_{abc} f$.

\iiiiind By theorem~4.90(iv) $d' \sim_{a'b'c'} e'$ and $d' \sim_{a'b'c'} f'$,

\iiiiind so $e \sim_{abc} f$ and $e' \sim_{a'b'c'} f'$,

\iiiiind so by theorem~4.90(i) $\C ef$.

\iiiind This shows that $d \sim_{abc} e \and d \sim_{abc} f \imp \C ef$.

\iiiind Suppose $d \simapart_{abc} e$ and $d \simapart_{abc} f$.

\iiiiind By theorem~4.90(v) $d' \simapart_{a'b'c'} e'$ and $d'
\simapart_{a'b'c'} f'$,

\iiiiind so $e \sim_{abc} f$ and $e' \sim_{a'b'c'} f'$,

\iiiiind so by theorem~4.90(i) $\C ef$.

\iiiind This shows that $d \simapart_{abc} e \and d \simapart_{abc} f \imp
\C ef$.

\iiiind Suppose $d \sim_{abc} e$ and $d \simapart_{abc} f$.

\iiiiind By theorem~4.90(iv,v) $d' \sim_{a'b'c'} e'$ and $d' \simapart_{a'b'c'}
f'$,

\iiiiind so $e \simapart_{abc} f$ and $e' \simapart_{a'b'c'} f'$,

\iiiiind so by theorem~4.90(ii) $\C ef$.

\iiiind This shows that $d \sim_{abc} e \and d \simapart_{abc} f \imp \C ef$.

\iiiind Suppose $d \simapart_{abc} e$ and $d \sim_{abc} f$.

\iiiiind By theorem~4.90(v,iv) $d' \simapart_{a'b'c'} e'$ and $d' \sim_{a'b'c'}
f'$,

\iiiiind so $e \simapart_{abc} f$ and $e' \simapart_{a'b'c'} f'$,

\iiiiind so by theorem~4.90(ii) $\C ef$.

\iiiind This shows that $d \simapart_{abc} e \and d \sim_{abc} f \imp \C
ef$.

\iiiind Thus in all four cases $\C ef$,

\iiiind contrary to hypothesis.

\iiind This shows that $\C ef$.

\iind This shows that $a,b,c,e \cp \imp \C ef$.

\iind Similarly the other cases, $a,b,d,e \cp$, $a,c,d,e \cp$ and $b,c,d,e
\cp$, each imply $\C ef$.

\iind Thus in all four cases $\C ef$.

\ind This shows that $\forall e,e',f,f'\ (T(e,e') \and T(f,f') \imp \C ef)$.

\medbreak

\ind (vii) follows directly from part~(vi), using theorem~4.4(v).

\medbreak

\ind (viii)

\ind Consider any points $e,e',f,f',g,g'$ such that $T(e,e')$ and $T(f,f')$ and
$T(g,g')$.

\iind By part~(vi) $\C ef$ and $\C eg$ and $\C fg$.

\iind Theorem~4.7(v) (addition of line segments) gives $\B(e,f,g) \imp
\B(e',f',g')$

\iind and $\B(e',f',g') \imp \B(e,f,g)$.

\ind This shows that $\forall e,e',f,f',g,g'\ (T(e,e') \and T(f,f') \and
T(g,g') \imp (\B(e,f,g) \iff \B(e',f',g')))$.

\medbreak

\ind (ix)

\ind Consider any points $e,e',f,f',g,g'$ such that $T(e,e')$ and $T(f,f')$ and
$T(g,g')$.

\iind By part~(vi) $\C ef$ and $\C eg$ and $\C fg$.

\iind Theorem~4.16 gives $e,f,g \cl \imp e',f',g' \cl$

\iind and $e',f',g' \cl \imp e,f,g \cl$.

\ind This shows that $\forall e,e',f,f',g,g'\ (T(e,e') \and T(f,f') \and
T(g,g') \imp (e,f,g \cl \iff e',f',g' \cl))$.

\medbreak

\ind (x)

\ind Consider any points $e,e',f,f',g,g',h,h'$ such that $T(e,e')$ and
$T(f,f')$ and $T(g,g')$ and $T(h,h')$.

\iind Suppose $e,f,g,h$ are contraplanar.

\iiind This means $e,f,g$ are contralinear and $h \out efg$,

\iiind so by part~(ix) $e',f',g'$ are contralinear,

\iiind and by part~(vi) $\cfour efgh{e'}{f'}{g'}{h'}$,

\iiind so by theorem~4.89 $h' \out e'f'g'$,

\iiind so $e',f',g',h'$ are contraplanar.

\iind This shows that $e,f,g,h \cp \imp e',f',g',h' \cp$.

\iind The converse is similar, with $T \equiv T_{abcd}^{a'b'c'd'}$ replaced by
$T_{a'b'c'd'}^{abcd}$.

\ind This shows that $\forall e,e',f,f',g,g',h,h'\ (T(e,e') \and T(f,f') \and
T(g,g') \T(h,h') \imp (e,f,g,h \cp \iff e',f',g',h' \cp))$.

This proves the theorem. \qed }

\subhead{4.10. The sum of line segments}

\defn The \i{sum} of two positive line segments, $\seg ab + \seg cd$, is the
positive line segment $\seg ae$, where $e$ is the unique point given by
theorem~4.6(iii) such that $\B(a,b,e)$ and $\seg cd \cong \seg be$.

\theorem 4.93.

\item{(i)} $\forall a,b,c\ (\B(a,b,c) \imp \seg ab + \seg bc \equiv \seg ac)$

\item{(ii)} $\forall^\#a,b\ \forall^\#c,d\ \forall e,f\ (\seg ab + \seg cd
= \seg ef \imp (a=e \and \B(a,b,f) \and \seg cd \cong \seg bf) \OR ({a=f} \and
\B(a,b,e) \and \seg cd \cong \seg be))$

\indentedlayout{

\proof

(i) follows directly from the definition.

\medbreak

(ii)

Consider any points $a,b,c,d,e,f$ such that $a \apart b$ and $c \apart d$ and
$\seg ab + \seg cd = \seg ef$.

\ind By definition $\seg ab + \seg cd \equiv \seg a{f'}$, where $f'$ is the
point such that $\B(a,b,f')$ and $\seg cd \cong \seg b{f'}$.

\ind Thus $\seg a{f'} = \seg ef$,

\ind so by theorem~2.38(iii) $(a=e \and f'=f) \OR (a=f \and f'=e)$,

\ind so $(a=e \and \B(a,b,f) \and \seg cd \cong \seg bf) \OR
(a=f \and \B(a,b,e) \and \seg cd \cong \seg be)$.

This shows that $\forall^\#a,b\ \forall^\#c,d\ \forall e,f\ (\seg ab + \seg cd =
\seg ef \imp (a=e \and \B(a,b,f) \and \seg cd \cong \seg bf) \OR ({a=f} \and
\B(a,b,e) \and \seg cd \cong \seg be))$. \qed }

\theorem 4.94. For any positive line segments $\seg ab$, $\seg cd$ and $\seg
ef$,

\item{(i)} $\seg ab + \seg cd \cong \seg cd + \seg ab$,

\item{(ii)} $(\seg ab + \seg cd) + \seg ef = \seg ab + (\seg cd + \seg ef)$,

\item{(iii)} $\seg ab \shorter \seg ab + \seg cd$,

\item{(iv)} $\seg ab \shorter \seg cd \iff \seg ab + \seg ef \shorter \seg cd
+ \seg ef$,

\item{(v)} $\seg ab \shorter \seg cd \iff \exists^\#g,h\ \seg ab + \seg gh
\cong \seg cd$

\indentedlayout{

\proof

Consider any positive line segments $\seg ab$, $\seg cd$ and $\seg ef$.

\ind (i)

\ind Now $\seg ab + \seg cd \equiv \seg ag$, for the point $g$ such that
$\B(a,b,g)$ and $\seg cd \cong \seg bg$,

\ind and $\seg cd + \seg ab \equiv \seg ch$, for the point $h$ such that
$\B(c,d,h)$ and $\seg ab \cong \seg dh$.

\ind By theorem~4.7(iii) (addition of line segments) $\seg ag \cong \seg ch$,

\ind i.e., $\seg ab + \seg cd \cong \seg cd + \seg ab$.

\medbreak

\ind (ii)

\ind Now $\seg ab + \seg cd \equiv \seg a{g_1}$, for the point $g_1$ such that
$\B(a,b,g_1)$ and $\seg cd \cong \seg b{g_1}$,

\ind and $\seg a{g_1} + \seg ef \equiv \seg a{g_2}$, for the point $g_2$ such
that $\B(a,g_1,g_2)$ and $\seg ef \cong \seg{g_1}{g_2}$.

\ind Thus $(\seg ab + \seg cd) + \seg ef \equiv \seg a{g_2}$.

\ind Also $\seg cd + \seg ef \equiv \seg c{h_1}$, for the point $h_1$ such that
$\B(c,d,h_1)$ and $\seg ef \cong \seg d{h_1}$,

\ind and $\seg ab + \seg c{h_1} \equiv \seg a{h_2}$, for the point $h_2$ such
that $\B(a,b,h_2)$ and $\seg c{h_1} \cong \seg b{h_2}$.

\ind Thus $\seg ab + (\seg cd + \seg ef) \equiv \seg a{h_2}$,

\ind and $\B_4(a,b,g_1,g_2)$, so $\B(b,g_1,g_2)$ and $\B(a,b,g_2)$,

\ind so, since $\seg b{g_1} \cong \seg cd$ and $\seg{g_1}{g_2} \cong \seg ef
\cong \seg d{h_1}$, theorem~4.7(iii) gives $\seg b{g_2} \cong \seg c{h_1}$.

\ind Since $\seg c{h_1} \cong \seg b{h_2}$, this gives $\seg b{g_2} \cong \seg
b{h_2}$,

\ind so by theorem~4.7(iii) $\seg a{g_2} \cong \seg a{h_2}$.

\ind By theorem~2.23(iii) $g_2 \sim_a g_1 \sim_a b \sim_a h_2$.

\ind Thus by theorem~4.3(iii) $g_2 = h_2$,

\ind so $(\seg ab + \seg cd) + \seg ef = \seg ab + (\seg cd + \seg ef)$.

\medbreak

\ind (iii)

\ind Now $\seg ab + \seg cd \equiv \seg ae$, for the point $e$ such that
$\B(a,b,e)$ and $\seg cd \cong \seg be$.

\ind By theorem~4.3(ii) $\seg ab \shorter \seg ae \equiv \seg ab + \seg cd$.

\medbreak

\ind (iv)

\ind Now $\seg ab + \seg ef \equiv \seg ag$, for the point $g$ such that
$\B(a,b,g)$ and $\seg ef \cong \seg bg$,

\ind and $\seg cd + \seg ef \equiv \seg ch$, for the point $h$ such that
$\B(c,d,h)$ and $\seg ef \cong \seg dh$.

\ind Then $b \in \seg ag$ and $d \in \seg ch$,

\ind and $\seg bg \cong \seg ef \cong \seg dh$.

\ind Suppose $\seg ab \shorter \seg cd$.

\iind An instance of theorem~4.5(i) (subtraction of line segments) is \newline
$\seg ab \incong \seg cd \imp \B(a,g,b) \OR \B(c,h,d) \OR \seg ag \incong \seg
ch \OR \seg bg \incong \seg dh$.

\iind Since $\seg ab \incong \seg cd$ and $\NOT\B(a,g,b)$ and $\NOT\B(c,h,d)$
and $\seg bg \cong \seg dh$, this gives $\seg ag \incong \seg ch$.

\iind Suppose $\seg ch \shorter \seg ag$.

\iiind By theorem~4.7(i) (addition of line segments) $d \out \seg ch \OR \seg
cd \shorter \seg ab \OR \seg dh \shorter \seg bg$,

\iiind but all three disjuncts are false.

\iind This shows that $\NOT\, \seg ch \shorter \seg ag$,

\iind so $\seg ag \shorter \seg ch$,

\iind i.e., $\seg ab + \seg ef \shorter \seg cd + \seg ef$.

\ind This shows that $\seg ab \shorter \seg cd \imp \seg ab + \seg ef \shorter
\seg cd + \seg ef$.

\ind Conversely suppose $\seg ab + \seg ef \shorter \seg cd + \seg ef$.

\iind This means that $\seg ag \shorter \seg ch$.

\iind By theorem~4.7(i) $b \out \seg ag \OR \seg ab \shorter \seg cd \OR \seg
bg \shorter \seg dh$,

\iind so in fact $\seg ab \shorter \seg cd$.

\ind This shows that $\seg ab + \seg ef \shorter \seg cd + \seg ef \imp \seg ab
\shorter \seg cd$.

\ind Thus $\seg ab \shorter \seg cd \iff \seg ab + \seg ef \shorter \seg
cd + \seg ef$.

\medbreak

\ind (v)

\ind Suppose $\seg ab \shorter \seg cd$.

\iind By theorem~4.3(iii) choose the point $h$ such that $b \sim_a h$ and
$\seg ah \cong \seg cd$.

\iind Since $\seg ab \shorter \seg cd \cong \seg ah$, theorem~4.3(v) gives
$\B(a,b,h)$.

\iind Then $\seg ab + \seg bh \equiv \seg ah \cong \seg cd$.

\iind Thus $\exists^\#g,h\ \seg ab + \seg gh \cong \seg cd$.

\ind This shows that $\seg ab \shorter \seg cd \imp \exists^\#g,h\ \seg ab +
\seg gh \cong \seg cd$.

\ind Conversely suppose $\exists^\#g,h\ \seg ab + \seg gh \cong \seg cd$.

\iind Choose such points $g,h$.

\iind By part~(iii) $\seg ab \shorter \seg ab + \seg gh \cong \seg cd$.

\ind This shows that $\exists^\#g,h\ \seg ab + \seg gh \cong \seg cd \imp \seg
ab \shorter \seg cd$.

\ind Thus $\seg ab \shorter \seg cd \iff \exists^\#g,h\ \seg ab + \seg gh \cong
\seg cd$.

This proves the theorem. \qed }

\theorem 4.95. For any positive line segments $\seg ab$, $\seg{a'}{b'}$,
$\seg cd$ and $\seg{c'}{d'}$,

\item{(i)} $\seg ab \shorter \seg{a'}{b'} \and \seg cd \shorter \seg{c'}{d'}
\imp \seg ab + \seg cd \shorter \seg{a'}{b'} + \seg{c'}{d'}$

\item{(ii)} $\seg ab + \seg cd \shorter \seg{a'}{b'} + \seg{c'}{d'} \imp \seg ab
\shorter \seg{a'}{b'} \OR \seg cd \shorter \seg{c'}{d'}$

\item{(iii)} $\seg ab \cong \seg{a'}{b'} \and \seg cd \cong \seg{c'}{d'} \imp
\seg ab + \seg cd \cong \seg{a'}{b'} + \seg{c'}{d'}$

\indentedlayout{

\proof

Consider any positive line segments $\seg ab$, $\seg{a'}{b'}$, $\seg cd$ and
$\seg{c'}{d'}$.

\ind (i)

\ind Suppose $\seg ab \shorter \seg{a'}{b'}$ and $\seg cd \shorter
\seg{c'}{d'}$.

\iind By theorem~4.94(i,iv) $\seg ab + \seg cd \shorter \seg{a'}{b'} + \seg cd
\shorter \seg{a'}{b'} + \seg{c'}{d'}$.

\ind This shows that $\seg ab \shorter \seg{a'}{b'} \and \seg cd \shorter
\seg{c'}{d'} \imp \seg ab + \seg cd \shorter \seg{a'}{b'} + \seg{c'}{d'}$.

\medbreak

\ind (ii)

\ind Suppose $\seg ab + \seg cd \shorter \seg{a'}{b'} + \seg{c'}{d'}$.

\iind Then $\seg ab + \seg cd \shorter \seg{a'}{b'} + \seg cd \OR
\seg{a'}{b'} + \seg cd \shorter \seg{a'}{b'} + \seg{c'}{d'}$,

\iind so by theorem~4.94(i,iv) $\seg ab \shorter \seg{a'}{b'} \OR \seg cd
\shorter \seg{c'}{d'}$.

\ind This shows that $\seg ab + \seg cd \shorter \seg{a'}{b'} + \seg{c'}{d'}
\imp \seg ab \shorter \seg{a'}{b'} \OR \seg cd \shorter \seg{c'}{d'}$.

\medbreak

\ind (iii) follows from (ii).

This proves the theorem. \qed }

\theorem 4.96.

\item{(i)} $\forall^\# a,b\ \forall^\# c,d\ \forall a',b',c'\
(\seg ab + \seg cd \shorter \seg{a'}{c'} \imp \seg ab \shorter \seg{a'}{b'} \OR
\seg cd \shorter \seg{b'}{c'})$

\item{(ii)} $\forall a,b,c\ \forall^\# a',b'\ \forall^\# c',d'\
(\seg ab \shortereq \seg{a'}{b'} \and \seg bc \shortereq \seg{c'}{d'} \imp \seg
ac \shortereq \seg{a'}{b'} + \seg{c'}{d'})$

\item{(iii)} $\forall a,b,c\ (b \apart a,c \imp \seg ac \shortereq \seg ab +
\seg bc)$

\item{(iv)} $\forall a,b,c\ \forall^\# a',b'\ \forall^\# c',d'\
(\seg ab \shorter \seg{a'}{b'} \and \seg bc \shortereq \seg{c'}{d'} \imp \seg ac
\shorter \seg{a'}{b'} + \seg{c'}{d'})$

\item{(v)} $\forall a,b,c\ (b \out \seg ac \imp \seg ac \shorter \seg ab + \seg
bc)$

\indentedlayout{

\proof

(i)

Consider any separate points $a,b$, separate points $c,d$, and points
$a',b',c'$.

\ind Now $\seg ab + \seg cd \equiv \seg a{d^*}$, for the point $d^*$ such that
$\B(a,b,d^*)$ and $\seg cd \cong \seg b{d^*}$.

\ind An instance of theorem~4.7(i) (addition of line segments) is \newline
$\seg a{d^*} \shorter \seg{a'}{c'} \imp b \out \seg a{d^*} \OR \seg ab \shorter
\seg{a'}{b'} \OR \seg b{d^*} \shorter \seg{b'}{c'}$.

\ind By theorem~2.40(ix) $b \in \seg a{d^*}$.

\ind Thus $\seg ab + \seg cd \shorter \seg{a'}{c'} \imp \seg ab \shorter
\seg{a'}{b'} \OR \seg cd \shorter \seg{b'}{c'}$.

This shows that $\forall^\# a,b\ \forall^\# c,d\ \forall a',b',c'\ (\seg ab +
\seg cd \shorter \seg{a'}{c'} \imp \seg ab \shorter \seg{a'}{b'} \OR \seg cd
\shorter \seg{b'}{c'})$.

\medbreak

(ii) is the contrapositive of part~(i), with primes added or removed from
variables.

\medbreak

(iii) follows immediately from part~(ii).

\medbreak

(iv)

Consider any points $a,b,c$, separate points $a',b'$, and separate points
$c',d'$ such that $\seg ab \shorter \seg{a'}{b'}$ and $\seg bc \shortereq
\seg{c'}{d'}$.

\ind By theorem~4.6(ii) choose points $d,e$ such that $\seg ab \shorter \seg
de \shorter \seg{a'}{b'}$.

\ind By theorem~4.4(i) $d \apart e$,

\ind so by part~(ii) and theorem~4.94(iv) $\seg ac \shortereq \seg de +
\seg{c'}{d'} \shorter \seg{a'}{b'} + \seg{c'}{d'}$.

This shows that $\forall a,b,c\ \forall^\# a',b'\ \forall^\# c',d'\ (\seg ab
\shorter \seg{a'}{b'} \and \seg bc \shortereq \seg{c'}{d'} \imp \seg ac \shorter
\seg{a'}{b'} + \seg{c'}{d'})$.

\medbreak

(v)

Consider any points $a,b,c$ such that $b \out \seg ac$.

\ind By theorem~2.40(iv) $b \apart a,c$.

\ind Then $\seg ab + \seg bc \equiv \seg a{c^*}$, for the point $c^*$ such that
$\B(a,b,c^*)$ and $\seg bc \cong \seg b{c^*}$.

\ind By theorem~2.40(ii) $b \in \seg a{c^*}$,

\ind so by theorem~4.8(ii) $\seg ab \shorter \seg ab \OR \seg b{c^*}
\shorter \seg bc \OR \seg a{c^*} \longer \seg ac$,

\ind so in fact $\seg ac \shorter \seg a{c^*} \equiv \seg ab + \seg bc$.

This shows that $\forall a,b,c\ (b \out \seg ac \imp \seg ac \shorter \seg ab +
\seg bc)$. \qed }

\medskip\f
In this section the variables $m$ and $n$ range over positive integers.

\defn For any $n$ and any positive line segment $\seg ab$, define the positive
line segment $n \cdot \seg ab$ by
$$\eqalign{
1\cdot\seg ab &\equiv \seg ab \cr
\forall n\ \ (n+1)\cdot\seg ab &\equiv n\cdot\seg ab + \seg ab.
}$$

\theorem 4.97. $\forall n\ \forall^\#a,b\ \exists d\ (n\cdot\seg ab \equiv \seg
ad \and b \sim_a d)$

\indentedlayout{

\proof

Consider any separate points $a,b$.

\ind Define an inductive hypothesis $P_n$, for $n\from\Z^+$, as $\exists d\
(n\cdot\seg ab \equiv \seg ad \and b \sim_a d)$.

\ind $P_1$ is immediately true.

\ind Consider any $n$ such that $P_n$ holds.

\iind Thus $n \cdot \seg ab \equiv \seg ad$, for a point $d$ such that $b
\sim_a d$.

\iind Then $(n+1) \cdot \seg ab \equiv n \cdot \seg ab + \seg ab \equiv \seg
ad + \seg ab \equiv \seg ae$, for the point $e$ such that $\B(a,d,e)$ and $\seg
ab \cong \seg ae$.

\iind By theorem~2.23(iii) $b \sim_a d \sim_a e$.

\iind Thus $\exists e\ ((n+1) \cdot \seg ab \equiv \seg ae \and b \sim_a e)$,
i.e., $P_{n+1}$.

\ind This shows that $\forall n\ (P_n \imp P_{n+1})$.

\ind Hence by induction $\forall n\ P_n$.

This shows that $\forall n\ \forall^\#a,b\ \exists d\ (n\cdot\seg ab \equiv \seg
ad \and b \sim_a d)$. \qed }

\theorem 4.98.

\item{(i)} $\forall m,n\ \forall^\#a,b\ (m+n)\cdot\seg ab \cong m\cdot\seg ab
+ n\cdot\seg ab$

\item{(ii)} $\forall n\ \forall^\#a,b\ \forall^\#c,d\ n\cdot(\seg ab+\seg cd)
\cong n\cdot\seg ab + n\cdot\seg cd$

\item{(iii)} $\forall m,n\ \forall^\#a,b\ (mn)\cdot\seg ab \cong
m\cdot(n\cdot\seg ab)$

\item{(iv)} $\forall n\ \forall^\#a,b\ \forall^\#c,d\ (\seg ab \shorter \seg
cd \iff n\cdot\seg ab \shorter n\cdot \seg cd)$

\item{(v)} $\forall m,n\ \forall^\#a,b\ (m\cdot\seg ab \shorter n\cdot\seg ab
\iff m < n)$

\indentedlayout{

\proof

(i),(ii),(iv) follow by induction on $n$, using theorem~4.94 and theorem~4.95.

\smallbreak

(iii) follows from part~(i) by induction on $m$.

\medbreak

(v)

Consider any $m,n$ and any separate points $a,b$.

\ind Suppose $m < n$.

\iind Then
$$\eqqalign\quad{
m\cdot\seg ab
&\shorter m\cdot\seg ab + (n-m)\cdot\seg ab &\text{by theorem~4.94(iii)}\cr
&\cong n\cdot\seg ab &\text{by part~(i)}\cr
}$$

\ind This shows that $m < n \imp m\cdot\seg ab \shorter n\cdot\seg ab$.~(1)

\ind Similarly $n < m \imp n\cdot\seg ab \shorter m\cdot\seg ab$.~(2)

\ind It is immediate that $m = n \imp m\cdot\seg ab = n\cdot\seg ab$.~(3)

\ind By (2) and (3), $m\cdot\seg ab \shorter n\cdot\seg ab \imp m < n$.~(4)

\ind By (1) and (4), $m\cdot\seg ab \shorter n\cdot\seg ab \iff m < n$.

This shows that $\forall m,n\ \forall^\#a,b\ (m\cdot\seg ab \shorter n\cdot\seg
ab \iff m < n)$. \qed }

\subhead{4.11. The sum of angles}

\defn An angle $\angle abc$ is \i{contralinear} iff the points $a,b,c$ are
contralinear.

\theorem 4.99.

\item{(i)} $\forall^\text{cl} a,b,c\ \forall^\text{cl} d,e,f\ \exists!g\
(a \simapart_{bc,abc} g \and \seg ef \cong \seg bg \and \angle def \cong \angle
cbg)$

\item{(ii)} $\forall P\ \forall^\# b,c\from P\ \forall g_1,g_2\ (g_1
\sim_{bc,P} g_2 \and \angle cb{g_1} \cong \angle cb{g_2} \imp g_1 \sim_b g_2)$

\item{(iii)} $\forall^\text{cl} a,b,d\ \forall^\text{cl} e,f,g\ (\angle efg
\acute \imp \exists!c\ (c \simapart_{ab,abd} d \and \angle acb \isright \and
\angle bac \cong \angle efg))$

\indentedlayout{

\proof

(i)

Consider any contralinear points $a,b,c$ and any contralinear points $d,e,f$.

\ind By theorem~4.3(iv) choose the point $d'$ such that $c \sim_b d'$ and
$\seg ed \cong \seg b{d'}$.

\ind Then $a \out bc = bd'$, so $a,b,d'$ are contralinear,

\ind and $abc = abd'$.

\ind By theorem~4.15(iii) choose the point $g$ such that $a \simapart_{bc,abc}
g$ and $\seg ef \cong \seg bg$ and $\seg df \cong \seg{d'}g$.

\ind Then $\triangle def \cong \triangle{d'}bg$,

\ind so by theorem~4.24(ii) (side-side-side) and theorem~2.62(iv) $\angle def
\cong \angle{d'}bg = \angle cbg$.

\ind Thus $\exists g\ (a \simapart_{bc,abc} g \and \seg ef \cong \seg bg \and
\angle def \cong \angle cbg)$.

\ind To show uniqueness consider any points $g_1,g_2$ such that $a
\simapart_{bc,abc} g_1,g_2$ and $\seg ef \cong \seg b{g_1}, \seg b{g_2}$ and
$\angle def \cong \angle cb{g_1}, \angle cb{g_2}$.

\iind By theorem~2.62(iv) $\angle def \cong \angle cb{g_1} = \angle{d'}b{g_1}$
and $\angle def \cong \angle cb{g_2} = \angle{d'}b{g_2}$,

\iind so by theorem~4.25(ii) (side-angle-side) $\triangle def \cong
\triangle{d'}b{g_1},\triangle{d'}b{g_2}$, i.e., $\seg df \cong \seg{d'}{g_1},
\seg{d'}{g_2}$,

\iind so by theorem~4.15(iii) $g_1=g_2$.

\ind This shows that $\exists^{\le1}g\ (a \simapart_{bc,abc} g \and \seg ef
\cong \seg bg \and \angle def \cong \angle cbg)$.

\ind Thus $\exists!g\ (a \simapart_{bc,abc} g \and \seg ef \cong \seg bg \and
\angle def \cong \angle cbg)$.

This shows that $\forall^\text{cl} a,b,c\ \forall^\text{cl} d,e,f\ \exists!g\ (a
\simapart_{bc,abc} g \and \seg ef \cong \seg bg \and \angle def \cong \angle
cbg)$.

\medbreak

(ii)

Consider any plane $P$, any separate points $b,c\from P$, and any points
$g_1,g_2$ such that $g_1 \sim_{bc,P} g_2$ and $\angle cb{g_1} \cong \angle
cb{g_2}$.

\ind Then $g_1,g_2 \in P$ and $g_1,g_2 \out bc$ and $g_1,g_2 \apart b$.

\ind By theorem~4.11 choose points $h_1,h_2$ such that $\B(b,h_1,g_1)$ and
$\B(b,h_2,g_2)$ and $\seg b{h_1} \cong \seg b{h_2}$.

\ind By theorem~2.17(vii) $h_1 \sim_{bc,P} g_1 \sim_{bc,P} g_2 \sim_{bc,P} h_2$.

\ind By theorem~2.62(v) $\angle cb{h_1} = \angle cb{g_1} \cong
\angle cb{g_2} = \angle cb{h_2}$,

\ind so by theorem~4.25(ii) (side-angle-side) $\triangle cb{h_1} \cong
\triangle cb{h_2}$, i.e., $\seg c{h_1} \cong \seg c{h_2}$.

\ind Then by theorem~4.15(ii) $h_1=h_2$,

\ind so $g_1 \sim_b h_1 = h_2 \sim_b g_2$.

This shows that $\forall P\ \forall^\# b,c\from P\ \forall g_1,g_2\ (g_1
\sim_{bc,P} g_2 \and \angle cb{g_1} \cong \angle cb{g_2} \imp g_1 \sim_b g_2)$.

\medbreak

(iii)

Consider any contralinear points $a,b,d$ and any acute contralinear angle
$\angle efg$.

\ind Define the plane $P \equiv abd$.

\ind By part~(i) choose the point $h$ such that $h \simapart_{ab,P} d$
and $\seg fg \cong \seg ah$ and $\angle efg \cong \angle bah$.

\ind Then $h \in P$ and $h \out ab$, so $h \apart a$ and $b \out ah$,

\ind so by theorem~4.42 choose the point $c$ such that $bc \perp_c ah$.

\ind Then $c \in ah \liesin P$,

\ind and, since $\angle bah \cong \angle efg$, which is acute, theorem~4.62(i)
gives $h \sim_a c$.

\ind so by theorem~2.23(vii) $h \sim_{ab,P} c$,

\ind so $c \sim_{ab,P} h \simapart_{ab,P} d$.

\ind Also, $a \apart c$, so $\angle acb$ is right,

\ind and by theorem~2.62(iv) $\angle bac = \angle bah \cong \angle efg$.

\ind So $\exists c\ (c \simapart_{ab,P} d \and \angle acb \isright \and \angle
bac \cong \angle efg)$.

\ind To show uniqueness consider any points $c_1,c_2$ such that $c_1,c_2
\simapart_{ab,P} d$ and $\angle a{c_1}b,\angle a{c_2}b$ are right and $\angle
ba{c_1},\angle ba{c_2} \cong \angle efg$.

\iind Then $c_1 \sim_{ab,P} c_2$ and $\angle ba{c_1} \cong \angle ba{c_2}$,

\iind so by part~(ii) $c_1 \sim_a c_2$,

\iind so $c_1,c_2 \in ac_1$ and $bc_1 \perp_{c_1} ac_1$ and $bc_2 \perp_{c_2}
ac_2 = ac_1$,

\iind and $c_1 \out ab$, so $b \out ac_1$,

\iind so by theorem~4.42 $c_1=c_2$.

\ind This shows that $\exists^{\le1} c\ (c \simapart_{ab,P} d \and \angle acb
\isright \and \angle bac \cong \angle efg)$.

\ind Thus $\exists!c\ (c \simapart_{ab,P} d \and \angle acb \isright \and
\angle bac \cong \angle efg)$.

This shows that $\forall^\text{cl} a,b,d\ \forall^\text{cl} e,f,g\ (\angle efg
\acute \imp \exists!c\ (c \simapart_{ab,abd} d \and \angle acb \isright \and
\angle bac \cong \angle efg))$. \qed }

\defn The \i{sum} of two contralinear angles, $\angle abc + \angle def$, is the
angle $\angle abg$, where $g$ is the unique point given by theorem~4.99(i) such
that $g \simapart_{bc,abc} a$ and $\seg ef \cong \seg bg$ and $\angle def \cong
\angle cbg$.

\medskip\f
From now on in this section, the variables $\alpha,\beta,\gamma$ (possibly with
primes) range over contralinear angles.

\theorem 4.100.

\item{(i)} $\forall P\ \forall a,b,c,d\from P\ (a \apart c \and
b \simapart_{ac,P} d \imp \angle bac + \angle cad = \angle bad)$

\item{(ii)} $\forall\alpha,\alpha',\beta\ (\alpha+\beta \incong \alpha'+\beta
\imp \alpha \incong \alpha')$

\item{(iii)} $\forall\alpha,\beta,\beta'\ (\alpha+\beta \incong \alpha+\beta'
\imp \beta \incong \beta')$

\item{(iv)} $\forall\alpha,\alpha',\beta,\beta'\ (\alpha = \alpha' \and
\beta \cong \beta' \imp \alpha+\beta = \alpha'+\beta')$

\indentedlayout{

\proof

(i)

Consider any plane $P$ and any points $a,b,c,d\from P$ such that $a \apart c$
and $b \simapart_{ac,P} d$.

\ind Then $b,d \out ac$, so $b,a,c$ and $c,a,d$ are contralinear.

\ind Now $\angle bac + \angle cad \equiv \angle bag$, for the point $g$ such
that $g \simapart_{ac,P} b$ and $\seg ad \cong \seg ag$ and $\angle cad \cong
\angle cag$.

\ind But $d$ satisfies these conditions,

\ind so $d = g$,

\ind so by theorem~2.62(iv) $\angle bac + \angle cad \equiv \angle bag = \angle
bad$.

This shows that $\forall P\ \forall a,b,c,d\from P\ (a \apart c \and b
\simapart_{ac,P} d \imp \angle bac + \angle cad = \angle bad)$.

\medbreak

(ii)

Consider any contralinear angles $\alpha\equiv\angle abc$,
$\alpha'\equiv\angle{a'}{b'}{c'}$, $\beta\equiv\angle def$ such that $\alpha +
\beta \incong \alpha' + \beta$.

\ind Now $\alpha + \beta \equiv \angle abg$, for the point $g$ such
that $g \simapart_{bc,abc} a$ and $\seg ef \cong \seg bg$ and $\angle def \cong
\angle cbg$,

\ind and $\alpha' + \beta \equiv \angle{a'}{b'}{g'}$, for the
point $g'$ such that $g' \simapart_{b'c',a'b'c'} a'$ and $\seg ef \cong
\seg{b'}{g'}$ and $\angle def \cong \angle{c'}{b'}{g'}$.

\ind Thus $\angle abg \incong \angle{a'}{b'}{g'}$.

\ind Also $\angle cbg \cong \angle def \cong \angle{c'}{b'}{g'}$.

\ind So by theorem~4.28(iv) (addition of angles) $\angle abc \incong
\angle{a'}{b'}{c'}$.

This shows that $\forall\alpha,\alpha',\beta\ (\alpha+\beta \incong
\alpha'+\beta \imp \alpha \incong \alpha')$.

\medbreak

(iii)

Consider any contralinear angles $\alpha\equiv\angle abc$, $\beta\equiv\angle
def$, $\beta'\equiv\angle{d'}{e'}{f'}$ such that $\alpha + \beta \incong \alpha
+ \beta'$.

\ind Now $\alpha + \beta \equiv \angle abg$, for the point $g$ such that $g
\simapart_{bc,abc} a$ and $\seg ef \cong \seg bg$ and $\angle def \cong \angle
cbg$,

\ind and $\alpha + \beta' \equiv \angle ab{g'}$, for the point $g'$ such that
$g' \simapart_{bc,abc} a$ and $\seg{e'}{f'} \cong \seg b{g'}$ and
$\angle{d'}{e'}{f'} \cong \angle cb{g'}$.

\ind Thus $\angle abg \incong \angle ab{g'}$,

\ind so by theorem~4.28(iv) (addition of angles) $\angle cbg \incong \angle
cb{g'}$,

\ind so $\angle def \incong \angle{d'}{e'}{f'}$.

This shows that $\forall\alpha,\beta,\beta'\ (\alpha+\beta \incong \alpha+\beta'
\imp \beta \incong \beta')$.

\medbreak

(iv)

Consider any contralinear angles $\alpha \equiv \angle abc$, $\alpha' \equiv
\angle{a'}{b'}{c'}$, $\beta$, and $\beta'$, such that $\alpha = \alpha'$ and
$\beta \cong \beta'$.

\ind Now $\alpha+\beta \equiv \angle abg$, where $g \simapart_{bc,abc} a$ and
$\beta \cong \angle cbg$,

\ind and $\alpha'+\beta' \equiv \angle{a'}{b'}{g'}$, where $g'
\simapart_{b'c',a'b'c'} a'$ and $\beta' \cong \angle{c'}{b'}{g'}$.

\ind Since $\alpha = \alpha'$ theorem~2.62(vi) gives $b = b'$ and $a \sim_b
a'$ and $c \sim_b c'$,

\ind so $bc=b'c' \liesin a'b'c'$ and $a \in a'b' \liesin a'b'c'$, so
$abc=a'b'c'$,

\ind and $a \out bc$, so $ba \apart bc$, so by theorem~2.23(vi) $a
\sim_{bc,abc} a'$.

\ind Thus $g \simapart_{bc,abc} a \sim_{bc,abc} a' \simapart_{bc,abc} g'$,

\ind and, using theorem~2.62(vi), $\angle cbg \cong \beta \cong \beta' \cong
\angle{c'}{b'}{g'} = \angle cb{g'}$,

\ind so by theorem~4.99(ii) $g \sim_b g'$,

\ind so by theorem~2.62(iv) $\angle abg = \angle{a'}b{g'}$,

\ind i.e., $\alpha+\beta = \alpha'+\beta'$.

This shows that $\forall\alpha,\alpha',\beta,\beta'\ (\alpha = \alpha' \and
\beta \cong \beta' \imp \alpha+\beta = \alpha'+\beta')$. \qed }

\theorem 4.101. $\forall\alpha,\beta\ \alpha+\beta \cong \beta+\alpha$

\indentedlayout{

\proof

Consider any contralinear angles $\alpha\equiv\angle abc$ and $\beta\equiv\angle
def$.

\ind Now $\angle abc + \angle def \equiv \angle abg$, for the point $g$ such
that $g \simapart_{bc,abc} a$ and $\seg ef \cong \seg bg$ and $\angle def \cong
\angle cbg$.

\ind Then
$$\eqqalign\quad{
\angle abc + \angle def &\equiv \angle abg
\cong \angle gba &\text{by theorem~4.19(i)}\cr
&= \angle gbc + \angle cba &\text{by theorem~4.100(i)}\cr
&\cong \angle cbg + \angle abc &\text{by theorem~4.19(i) and
theorem~4.100(ii,iii)}\cr
&\cong \angle def + \angle abc &\text{by theorem~4.100(ii).}\cr
}$$

This shows that $\forall\alpha,\beta\ \alpha+\beta \cong \beta+\alpha$. \qed }

\bigbreak\f
Recall that angles are limited to the range $[0^\circ,180^\circ]$, where
$180^\circ$ is a full angle (see theorem~4.21). This produces anomalies when
angles are added: $10^\circ + (120^\circ + 120^\circ) \cong 10^\circ + 120^\circ
\cong 130^\circ$, but $(10^\circ + 120^\circ) + 120^\circ \cong 130^\circ +
120^\circ \cong 110^\circ$. Addition of angles, $\alpha+\beta$, is only
guaranteed to behave sensibly if $\alpha$ and $\beta$ together are less than
$180^\circ$, i.e., one angle is less than the other's supplementary angle. In
this case we say that the pair of angles $(\alpha,\beta)$ is
\i{subsupplementary}.

\defn A pair of contralinear angles $(\angle abc, \angle def)$ is
\i{subsupplementary} (\i{sub.supp.}) iff any of the following equivalent
conditions is satisfied.

\item{(a)} $\exists g\!\apart\!b\ (\angle def \cong \angle cbg \and a
\sim_{bg,abc} c \and c \sim_{ba,abc} g)$

\item{(b)} $\exists g\!\apart\!b\ (\angle def \cong \angle cbg \and a
\sim_{bg,abc} c \and a \simapart_{bc,abc} g)$

\item{(c)} $\exists g\ (\angle def \cong \angle cbg \and c \sim_{ba,abc} g \and
a \simapart_{bc,abc} g)$

\item{(d)} $\exists a^*\ (\B(a,b,a^*) \and \angle def \smaller \angle{a^*}bc)$

\item{(e)} $\forall a^*\ (\B(a,b,a^*) \imp \angle def \smaller \angle{a^*}bc)$

\theorem 4.102.

\item{(i)} The five definitions of subsupplementary are equivalent.

\item{(ii)} $\forall P\ \forall^\text{cl} a,b,c\from P\ \forall^\text{cl}
b,c,d\from P\ (a \simapart_{bc,P} d \and (\angle abc, \angle cbd) \subsupp \iff
a \sim_{bd,P} c \and c \sim_{ba,P} d)$

\item{(iii)} $\forall\alpha,\alpha',\beta,\beta'\ ( (\alpha,\beta) \subsupp
\imp \alpha \smaller \alpha' \OR \beta \smaller \beta' \OR (\alpha',\beta')
\subsupp)$

\item{(iv)} $\forall\alpha,\beta\ (\alpha \isright \and \beta \acute \imp
(\alpha,\beta) \subsupp)$

\item{(v)} $\forall\alpha,\beta\ (\alpha,\beta \acutes \imp
(\alpha,\beta) \subsupp)$

\item{(vi)} $\forall\alpha,\beta\ ((\alpha,\beta) \subsupp \imp \alpha \acute
\OR \beta \acute)$

\item{(vii)} $\forall\alpha\ ((\alpha,\alpha) \subsupp \iff \alpha \acute)$

\item{(viii)} $\forall^\text{cl} a,b,c\ (\angle abc, \angle cab) \subsupp$

\item{(ix)} $\forall\alpha,\beta\ ((\alpha,\beta) \subsupp \imp
(\beta,\alpha) \subsupp)$

\indentedlayout{

\proof

(i)

Consider any contralinear angles $\angle abc, \angle def$.

\ind The equivalence of conditions~(a,b,c) is given by theorem~2.24(ii).

\ind Choose the plane $P \equiv abc$.

\ind Assume condition~(a).

\iind Consider any point $a^*$ such that $\B(a,b,a^*)$.

\iiind By condition~(a) choose a point $g$ such that $\angle def \cong \angle
cbg$ and $a \sim_{bg,P} c$ and $c \sim_{ba,P} g$.

\iiind By theorem~2.24(ii) $a \simapart_{bc,P} g$.

\iiind Also $a^* \in ab \liesin P$ and $g \in P$,

\iiind and $g \out ba=ba^*$, so $a,a^* \out bg$,

\iiind so $a^* \simapart_{bg,P} a \sim_{bg,P} c$.

\iiind Also $c \out ba=ba^*$, so $a,a^* \out bc$,

\iiind so $a^* \simapart_{bc,P} a \simapart_{bc,P} g$,

\iiind so by theorem~4.30(ii) $\angle cbg \smaller \angle cb{a^*}$,

\iiind so $\angle def \cong \angle cbg \smaller \angle cb{a^*} \cong
\angle{a^*}bc$.

\iind This shows that $\forall a^*\ (\B(a,b,a^*) \imp \angle def \smaller
\angle{a^*}bc)$, i.e., condition~(e).

\ind This shows that condition~(a) implies condition~(e).

\ind Condition~(e) immediately implies condition~(d), since $\exists a^*\
\B(a,b,a^*)$.

\ind Assume condition~(d).

\iind Hence choose a point $a^*$ such that $\B(a,b,a^*)$ and $\angle def
\smaller \angle{a^*}bc$.

\iind Then $a^* \in ab \liesin P$,

\iind and $c \out ba=ba^*$, so $a,a^* \out bc$.

\iind By theorem~4.30(i) choose a point $g\from P$ such that $g \sim_{bc,P} a^*$
and $\angle def \cong \angle cbg$.

\iind Thus $a \simapart_{bc,P} a^* \sim_{bc,P} g$.

\iind Also $\angle cbg \cong \angle def \smaller \angle{a^*}bc \cong \angle
cb{a^*}$,

\iind so by theorem~4.30(ii) $c \simapart_{bg,P} a^*$,

\iind so $a^* \out bg$, so $g \out ba^*=ba$, so $a \out bg$,

\iind giving $c \simapart_{bg,P} a^* \simapart_{bg,P} a$,

\iind so by theorem~2.24(ii) $c \sim_{ba,P} g$.

\iind Thus condition~(a) holds.

\ind This shows that condition~(d) implies condition~(a).

This shows that the five definitions of subsupplementary are equivalent.

\medbreak

(ii)

Consider any plane $P$, any contralinear points $a,b,c \in P$, and any
contralinear points $b,c,d \in P$.

\ind Suppose $a \sim_{bd,P} c$ and $c \sim_{ba,P} d$.

\iind Then by definition~(a) $(\angle abc, \angle cbd)$ is subsupplementary,

\iind and by theorem~2.24(ii) $a \simapart_{bc,P} d$.
\ind This shows that $a \sim_{bd,P} c \and c \sim_{ba,P} d \imp a
\simapart_{bc,P} d \and (\angle abc, \angle cbd) \subsupp$.

\ind Conversely suppose $a \simapart_{bc,P} d$ and $(\angle abc, \angle cbd)$ is
subsupplementary.

\iind Choose a point $g \apart b$ such that $\angle cbd \cong \angle cbg$ and
$a \sim_{bg,P} c$ and $c \sim_{ba,P} g$.

\iind Then by theorem~2.24(ii) $g \simapart_{bc,P} a \simapart_{bc,P} d$,

\iind so by theorem~4.30(iii) $bg = bd$,

\iind so $a \sim_{bd,P} c$;

\iind also $d \out bc$, so $bd \apart bc$,

\iind so by theorem~2.23(vi) $g \sim_b d$;

\iind and $a \out bd$, so $bd \apart ba$,

\iind so by theorem~2.23(vi) again $c \sim_{ba,P} g \sim_{ba,P} d$.

\ind This show that $a \simapart_{bc,P} d \and (\angle abc, \angle
cbd)\subsupp \imp a \sim_{bd,P} c \and c \sim_{ba,P} d$.

This shows that $\forall P\ \forall^\text{cl} a,b,c\from P\ \forall^\text{cl}
b,c,d\from P\ (a \simapart_{bc,P} d \and (\angle abc, \angle cbd) \subsupp \iff
a \sim_{bd,P} c \and c \sim_{ba,P} d)$.

\medbreak

(iii)

Consider any contralinear angles $\alpha\equiv\angle abc$,
$\alpha'\equiv\angle{a'}{b'}{c'}$, $\beta$, $\beta'$ such that $(\alpha,\beta)$
is subsupplementary.

\ind Choose a point $a^*$ such that $\B(a^*,b,a)$ and a point $a^\dagger$ such
that $\B(a^\dagger,b',a')$.

\ind Then $\beta \smaller \angle{a^*}bc$,

\ind so $\beta \smaller \beta' \OR \beta' \smaller \angle{a^\dagger}{b'}{c'}
\OR \angle{a^\dagger}{b'}{c'} \smaller \angle{a^*}bc$.

\ind Now, $\beta' \smaller \angle{a^\dagger}{b'}{c'} \imp (\alpha',\beta')
\subsupp$,

\ind and by theorem~4.31(i) $\angle{a^\dagger}{b'}{c'} \smaller \angle{a^*}bc
\imp \alpha' \bigger \alpha$.

\ind So $\alpha \smaller \alpha' \OR \beta \smaller \beta' \OR (\alpha',\beta')
\subsupp$.

This shows that $\forall\alpha,\alpha',\beta,\beta'\ ( (\alpha,\beta) \subsupp
\imp \alpha \smaller \alpha' \OR \beta \smaller \beta' \OR (\alpha',\beta')
\subsupp)$.

\medbreak

(iv)

Consider any contralinear angles $\alpha\equiv\angle abc$ and $\beta$, such that
$\alpha$ is right and $\beta$ is acute.

\ind Choose a point $a^*$ such that $\B(a^*,b,a)$.

\ind Then $\angle{a^*}bc \cong \angle abc$, and so $\angle{a^*}bc$ is right,

\ind so by theorem~4.37(i) $\beta \smaller \angle{a^*}bc$,

\ind so $(\alpha,\beta)$ is subsupplementary.

This shows that $\forall\alpha,\beta\ (\alpha \isright \and \beta \acute \imp
(\alpha,\beta) \subsupp)$.

\medbreak

(v)

Consider any acute contralinear angles $\alpha\equiv\angle abc$ and $\beta$.

\ind Choose a point $a^*$ such that $\B(a^*,b,a)$.

\ind Then $\angle abc \smaller \angle{a^*}bc$,

\ind so $\angle{a^*}bc$ is obtuse,

\ind so by theorem~4.37(iv) $\beta \smaller \angle{a^*}bc$,

\ind so $(\alpha,\beta)$ is subsupplementary.

This shows that $\forall\alpha,\beta\ (\alpha,\beta \acutes \imp (\alpha,\beta)
\subsupp)$.

\medbreak

(vi)

Consider any contralinear angles $\alpha$ and $\beta$ such that $(\alpha,\beta)$
is subsupplementary.

\ind Choose separate points $a,b$,

\ind and by axiom~4.2 choose a point $a^*$ such that $\B(a,b,a^*)$ and $\seg ba
\cong \seg b{a^*}$.

\ind By theorem~4.45 choose a line $l$ such that $l \perp_b ab$,

\ind and choose a point $c\from l$ such that $c \apart b$.

\ind Then $\angle abc$ and $\angle{a^*}bc$ are right.

\ind By part~(iii), $\alpha \smaller \angle abc \OR \beta \smaller \angle{a^*}bc
\OR (\angle abc,\angle{a^*}bc) \subsupp$.

\ind But $(\angle abc,\angle{a^*}bc)$ is not subsupplementary, since if it
were version~(e) of the definition would give $\angle{a^*}bc \smaller
\angle{a^*}bc$.

\ind So in fact $\alpha \smaller \angle abc \OR \beta \smaller \angle{a^*}bc$,

\ind so by theorem~4.37(i) $\alpha \acute \OR \beta \acute$.

This shows that $\forall\alpha,\beta\ ((\alpha,\beta) \subsupp \imp \alpha
\acute \OR \beta \acute)$.

\medbreak

(vii)

Consider any contralinear angle $\alpha$.

\ind By part~(v), $\alpha \acute \imp (\alpha,\alpha) \subsupp$.

\ind By part~(vi), $(\alpha,\alpha) \subsupp \imp \alpha \acute$.

This shows that $\forall\alpha\ ((\alpha,\alpha) \subsupp \iff \alpha \acute)$.

\medbreak

(viii)

Consider any contralinear points $a,b,c$.

\ind Choose a point $a^*$ such that $\B(a,b,a^*)$.

\ind Then $c \out ab = a^*b$,

\ind so by theorem~4.19(i), theorem~2.62(v) and theorem~4.33(ii) $\angle cab
\cong \angle bac = \angle{a^*}ac \smaller \angle{a^*}bc$,

\ind so, by version~(d) of the definition, $(\angle abc, \angle cab)
\subsupp$.

This shows that $\forall^\text{cl} a,b,c\ (\angle abc, \angle cab) \subsupp$.

\medbreak

(ix)

Consider any contralinear angles $\alpha\equiv\angle abc$ and $\beta\equiv\angle
def$, such that $(\alpha,\beta)$ is subsupplementary.

\ind Choose a point $a^*$ such that $\B(a^*,b,a)$ and a point $d^*$ such that
$\B(d^*,e,d)$.

\ind Then $\angle def \smaller \angle{a^*}bc$,

\ind so by theorem~4.31(i) $\angle abc \smaller \angle{d^*}ef$,

\ind so $(\beta,\alpha)$ is subsupplementary.

This shows that $\forall\alpha,\beta\ ((\alpha,\beta) \subsupp \imp
(\beta,\alpha) \subsupp)$. \qed }

\theorem 4.103.

\item{(i)} $\forall\alpha,\beta\ ((\alpha,\beta) \subsupp \imp \alpha, \beta
\smaller \alpha + \beta)$

\item{(ii)} $\forall\alpha,\beta,\gamma\ ((\alpha,\beta),\, (\alpha,\gamma)
\subsupp \imp (\beta \smaller \gamma \iff \alpha+\beta \smaller \alpha+\gamma))$

\item{(iii)} $\forall\alpha,\beta,\gamma\ ((\alpha,\beta),\, (\alpha,\gamma)
\subsupp \imp (\beta \cong \gamma \iff \alpha + \beta \cong \alpha + \gamma))$

\item{(iv)} $\forall\alpha,\beta,\gamma\ ((\alpha,\beta) \subsupp \and
(\alpha+\beta,\gamma) \subsupp \iff (\beta,\gamma) \subsupp \and
(\alpha,\beta+\gamma) \subsupp)$

\item{(v)} $\forall\alpha,\beta,\gamma\ (\alpha+\beta \cong \full \cong
\alpha+\gamma \imp \beta \cong \gamma)$

\medskip\f
where $\full$ is an arbitrary full angle, i.e., an angle $\angle abc$ such that
$\B(a,b,c)$ (see theorem~4.21).

\indentedlayout{

\proof

(i)

Consider any contralinear angles $\alpha\equiv\angle abc$ and $\beta$ such that
$(\alpha,\beta)$ is subsupplementary.

\ind Since $(\alpha,\beta)$ is subsupplementary choose a point $g$ such that
$\beta \cong \angle cbg$ and $a \sim_{bg,abc} c$ and $c \sim_{ba,abc} g$.

\ind By theorem~2.24(ii) $a \simapart_{bc,abc} g$,

\ind so by theorem~4.100(i) $\angle abg = \angle abc + \angle cbg$,

\ind and by theorem~4.30(ii) $\angle abc \smaller \angle abg$ and $\angle cbg
\smaller \angle abg$.

\ind So $\alpha,\beta \smaller \alpha + \beta$.

This shows that $\forall\alpha,\beta\ ((\alpha,\beta) \subsupp \imp \alpha,
\beta \smaller \alpha + \beta)$.

\medbreak

(ii)

Consider any contralinear angles $\alpha\equiv\angle abc$, $\beta$, $\gamma$
such that $(\alpha,\beta)$ and $(\alpha,\gamma)$ are subsupplementary.

\ind Choose the plane $P \equiv abc$.

\ind Since $(\alpha,\beta)$ is subsupplementary choose a point $d$ such that
$\beta \cong \angle cbd$ and $a \sim_{bd,P} c$ and $c \sim_{ba,P} d$.

\ind By theorem~2.24(ii) $a \simapart_{bc,P} d$,

\ind so by theorem~4.100(i,iv) $\angle abd = \angle abc + \angle cbd =
\alpha + \beta$.

\ind Since $(\alpha,\gamma)$ is subsupplementary choose a point $e$ such that
$\gamma \cong \angle cbe$ and $a \sim_{be,P} c$ and $c \sim_{ba,P} e$.

\ind By theorem~2.24(ii) $a \simapart_{bc,P} e$,

\ind so by theorem~4.100(i,iv) $\angle abe = \angle abc + \angle cbe =
\alpha + \gamma$.

\ind We also have $d \simapart_{bc,P} a \simapart_{bc,P} e$ and
$d \sim_{ba,P} c \sim_{ba,P} e$.

\ind Then
$$\eqqalign\quad{
\beta \smaller \gamma
&\iff \angle cbd \smaller \angle cbe &\cr
&\iff c \simapart_{bd,P} e &\text{by theorem~4.30(ii), since $d \sim_{bc,P}
e$}\cr
&\iff a \simapart_{bd,P} e &\text{since $a \sim_{bd,P} c$}\cr
&\iff \angle abd \smaller \angle abe
&\text{by theorem~4.30(ii), since $d \sim_{ba,P} e$}\cr
&\iff \alpha + \beta \smaller \alpha + \gamma. &\cr
}$$

This shows that $\forall\alpha,\beta,\gamma\ ((\alpha,\beta),\, (\alpha,\gamma)
\subsupp \imp (\beta \smaller \gamma \iff \alpha+\beta \smaller
\alpha+\gamma))$.

\medbreak

(iii) follows immediately from (ii).

\medbreak

(iv)

Consider any contralinear angles $\alpha\equiv\angle abc$, $\beta$, $\gamma$
such that $(\alpha,\beta)$ and $(\alpha+\beta,\gamma)$ are subsupplementary.

\ind Choose the plane $P \equiv abc$.

\ind Since $(\alpha,\beta)$ is subsupplementary, part~(i) gives
$\beta \smaller \alpha + \beta$,

\ind so, since $(\alpha+\beta,\gamma)$ is subsupplementary, by
theorem~4.102(iii) $(\beta,\gamma)$ is subsupplementary.

\ind Since $(\alpha,\beta)$ is subsupplementary choose a point $d$ such that
$\beta \cong \angle cbd$ and $a \sim_{bd,P} c$ and $c \sim_{ba,P} d$,

\ind so $d \in P$ and $d \out ba$, so $P=abd$,

\ind and by theorem~2.24(ii) $a \simapart_{bc,P} d$.

\ind so by theorem~4.100(i,iv) $\angle abd = \angle abc + \angle cbd =
\alpha + \beta$,

\ind so $(\angle abd,\gamma)$ is subsupplementary,

\ind so choose a point $e$ such that $\gamma \cong \angle dbe$ and $a
\sim_{be,P} d$ and $d \sim_{ba,P} e$,

\ind so $e \in P$ and by theorem~2.24(ii) $a \simapart_{bd,P} e$,

\ind so by theorem~4.100(i,iv) $\angle abe = \angle abd + \angle dbe =
(\alpha+\beta)+\gamma$.

\ind Now, $c \sim_{bd,P} a \simapart_{bd,P} e$,

\ind so by theorem~4.100(i) $\angle cbe = \angle cbd+\angle dbe \cong
\beta+\gamma$.

\ind Also, since $c \sim_{ba,P} d \sim_{ba,P} e$ and $e \simapart_{bd,P} c$,
theorem~2.24(iv) gives $c \sim_{be,P} d$,

\ind so $a \sim_{be,P} d \sim_{be,P} c$.

\ind Thus $(\alpha,\beta+\gamma)$ is subsupplementary.

This shows that $\forall\alpha,\beta,\gamma\ ((\alpha,\beta) \subsupp \and
(\alpha+\beta,\gamma) \subsupp \imp (\beta,\gamma) \subsupp \and
(\alpha,\beta+\gamma) \subsupp)$.

The converse follows from this, with the help of theorem~4.101 and
theorem~4.102(ix).

This shows that $\forall\alpha,\beta,\gamma\ ((\alpha,\beta) \subsupp \and
(\alpha+\beta,\gamma) \subsupp \iff (\beta,\gamma) \subsupp \and
(\alpha,\beta+\gamma) \subsupp)$.

\medbreak

(v)

Consider any contralinear angles $\alpha\equiv\angle abc$, $\beta\equiv\angle
def$ and $\gamma\equiv\angle ghi$ such that $\alpha+\beta \cong \full \cong
\alpha+\gamma$.

\ind By theorem~4.99(i) choose the point $a^*$ such that $a^* \simapart_{bc,abc}
a$ and $\seg ef \cong \seg b{a^*}$ and $\angle def \cong \angle cb{a^*}$.

\ind Then $\angle ab{a^*} \equiv \alpha+\beta \cong \full$,

\ind so by theorem~4.21(vii) (full angles) $\B(a,b,a^*)$.

\ind Similarly choose the point $a^\dagger$ such that $a^\dagger
\simapart_{bc,abc} a$ and $\seg hi
\cong \seg b{a^\dagger}$ and $\angle ghi \cong \angle cb{a^\dagger}$.

\ind Then $\angle ab{a^\dagger} \equiv \alpha+\gamma \cong \full$,

\ind so by theorem~4.21(vii) (full angles) $\B(a,b,a^\dagger)$.

\ind Hence $a^* \sim_b a^\dagger$,

\ind so by theorem~2.62(iv) $\beta \equiv \angle def \cong \angle cb{a^*} =
\angle cb{a^\dagger} \cong \angle ghi \equiv \gamma$.

This shows that $\forall\alpha,\beta,\gamma\ (\alpha+\beta \cong \full \cong
\alpha+\gamma \imp \beta \cong \gamma)$. \qed }

\theorem 4.104. $\forall\alpha,\beta,\gamma\ ((\alpha,\beta),\,(\beta,\gamma)
\subsupp \imp \alpha + (\beta + \gamma) = (\alpha + \beta) + \gamma)$

\indentedlayout{

\proof

Consider any contralinear angles $\alpha\equiv\angle abc$, $\beta$, $\gamma$,
such that $(\alpha,\beta)$ and $(\beta,\gamma)$ are subsupplementary.

\ind Choose the plane $P \equiv abc$.

\ind Since $(\alpha,\beta)$ is subsupplementary choose a point $d$ such that
$\beta \cong \angle cbd$ and $a \sim_{bd,P} c$ and $c \sim_{ba,P} d$.

\ind Then $d \in P$ and $d \out ba$, so $P = abd$,

\ind and by theorem~2.24(ii) $a \simapart_{bc,P} d$,

\ind so by theorem~4.100(i,iv) $\angle abd = \angle abc + \angle cbd =
\alpha + \beta$.

\ind Since $(\beta,\gamma)$ is subsupplementary choose a point $e$ such that
$\gamma \cong \angle dbe$ and $c \sim_{be,P} d$ and $d \sim_{bc,P} e$.

\ind Then $e \in P$,

\ind and by theorem~2.24(ii) $c \simapart_{bd,P} e$,

\ind so $e \out bc,bd$,

\ind and by theorem~4.100(i) $\angle cbe = \angle cbd + \angle dbe \cong
\beta + \gamma$.

\ind Now, $a \simapart_{bc,P} d \sim_{bc,P} e$ and
$a \sim_{bd,P} c \simapart_{bd,P} e$,

\ind so by theorem~4.100(i,iv) $\alpha + (\beta+\gamma) = \angle abc + \angle
cbe = \angle abe = \angle abd + \angle dbe = (\alpha+\beta)+\gamma$.

This shows that $\forall\alpha,\beta,\gamma\ ((\alpha,\beta),\,(\beta,\gamma)
\subsupp \imp \alpha + (\beta + \gamma) = (\alpha + \beta) + \gamma)$. \qed }

\defn For any positive integer $n$ and any contralinear angle
$\alpha\equiv\angle abc$, define $n\alpha\equiv n\cdot\angle abc$ by
$$\eqalign{
1\alpha &\equiv \alpha \cr
\forall n\ \ (n+1)\alpha &\equiv n\alpha + \alpha.
}$$

\theorem 4.105.

\item{(i)} $\forall\alpha,\beta\ (\alpha,\beta \acutes \imp (\alpha \smaller
\beta \iff 2\alpha \smaller 2\beta))$

\item{(ii)} $\forall\alpha,\beta\ (2\alpha \incong 2\beta \imp \alpha \incong
\beta)$

\item{(iii)} $\forall\alpha,\beta\ (\alpha,\beta \acutes \imp
(2\alpha \cong 2\beta \imp \alpha \cong \beta))$

\item{(iv)} $\forall\alpha,\beta\ (\alpha,\beta \acutes \and
(2\alpha,\beta) \subsupp \imp 2(\alpha + \beta) \cong 2\alpha + 2\beta)$

\item{(v)} $\forall\alpha,\beta\ (\alpha,\beta \acutes \imp
(\alpha+\beta \acute \iff (2\alpha,2\beta) \subsupp))$

\indentedlayout{

\proof

(i)

Consider any acute contralinear angles $\alpha,\beta$.

\ind By theorem~4.102(v) $(\alpha,\alpha)$, $(\beta,\beta)$, $(\alpha,\beta)$
and $(\beta,\alpha)$ are subsupplementary.

\ind Suppose $\alpha \smaller \beta$.

\iind Then
$$\eqqalign\quad{
2\alpha &\equiv \alpha + \alpha &\cr
&\smaller \alpha + \beta &\text{by theorem~4.103(ii)}\cr
&\cong \beta + \alpha &\text{theorem~4.101}\cr
&\smaller \beta + \beta &\text{by theorem~4.103(ii)}\cr
&\equiv 2\beta. &\cr
}$$

\ind This shows that $\alpha \smaller \beta \imp 2\alpha \smaller 2\beta$.

\ind Suppose $2\alpha \smaller 2\beta$.

\iind Then $2\alpha \smaller \alpha + \beta \OR
\alpha + \beta \smaller 2\beta$.

\iind If $2\alpha \smaller \alpha + \beta$ then by
theorem~4.103(ii) $\alpha \smaller \beta$.

\iind If $\alpha + \beta \smaller 2\beta$ then by
theorem~4.101 and theorem~4.103(ii) $\alpha \smaller \beta$.

\iind Thus in each case $\alpha \smaller \beta$.

\ind This shows that $2\alpha \smaller 2\beta \imp \alpha \smaller \beta$.

This shows that $\forall\alpha,\beta\ (\alpha,\beta \acutes \imp (\alpha
\smaller \beta \iff 2\alpha \smaller 2\beta))$.

\medbreak

(ii)

For any contralinear angles $\alpha,\beta$, by theorem~4.100(ii,iii)
$$ 2\alpha
\incong 2\beta \imp 2\alpha \incong \alpha+\beta \OR \alpha+\beta \incong
2\beta \imp \alpha \incong \beta. $$

\medbreak

(iii) follows immediately from (i).

\medbreak

(iv)

Consider any acute contralinear angles $\alpha,\beta$ such that
$(2\alpha,\beta)$ is subsupplementary.

\ind By theorem~4.102(v) $(\alpha,\alpha)$, $(\alpha,\beta)$ and
$(\beta,\beta)$ are subsupplementary,

\ind and by theorem~4.103(iv) so is $(\alpha,\alpha+\beta)$,

\ind so by theorem~4.102(ix) so is $(\alpha+\beta,\alpha)$.

\ind Then
$$\kern-10pt\eqqalign\quad{
2(\alpha + \beta)
&\equiv (\alpha + \beta) + (\alpha + \beta) &\cr
&= ((\alpha + \beta) + \alpha) + \beta
&\text{by theorem~4.104}\cr
&\cong (\alpha + (\alpha + \beta)) + \beta
&\text{by theorem~4.101 and theorem~4.100(ii)}\cr
&= ((\alpha + \alpha) + \beta) + \beta
&\text{by theorem~4.104 and theorem~4.100(iv)}\cr
&= (\alpha + \alpha) + (\beta + \beta)
&\text{by theorem~4.104}\cr
&\equiv 2\alpha + 2\beta. &\cr
}$$

This shows that $\forall\alpha,\beta\ (\alpha,\beta \acutes \and (2\alpha,\beta)
\subsupp \imp 2(\alpha + \beta) \cong 2\alpha + 2\beta)$.

\medbreak

(v)

Consider any acute contralinear angles $\alpha,\beta$.

\ind Suppose $\alpha+\beta$ is acute.

\iind By theorem~4.102(v) $(\alpha,\beta)$ and $(\beta,\beta)$ and
$(\alpha+\beta,\alpha+\beta)$ are subsupplementary;

\iind so by theorem~4.103(iv) $(\beta,\alpha+\beta)$ and
$(\alpha,\beta+(\alpha+\beta))$ are subsupplementary.

\iind By theorem~4.101 and theorem~4.104 $\beta+(\alpha+\beta) \cong
(\alpha+\beta)+\beta = \alpha+(\beta+\beta)$,

\iind so by theorem~4.102(iii) $(\alpha,\alpha+(\beta+\beta))$ is
subsupplementary.

\iind By theorem~4.102(ix) $(\alpha+\beta,\beta)$ is subsupplementary,

\iind so by theorem~4.103(iv) $(\alpha,\beta+\beta)$ is subsupplementary.

\iind Hence by theorem~4.103(iv) again $(\alpha+\alpha,\beta+\beta)$ is
subsupplementary,

\iind i.e., $(2\alpha,2\beta)$ is subsupplementary.

\ind This shows that $\alpha+\beta \acute \imp (2\alpha,2\beta) \subsupp$.

\ind Conversely suppose $(2\alpha,2\beta)$ is subsupplementary.

\iind By theorem~4.102(v) $(\alpha,\alpha)$, $(\alpha,\beta)$ and
$(\beta,\beta)$ are subsupplementary.

\iind Since $(\alpha,\alpha)$ and $(\alpha+\alpha,\beta+\beta)$ are
subsupplementary, by theorem~4.103(iv) so are $(\alpha,\beta+\beta)$ and
$(\alpha,\alpha+(\beta+\beta))$.

\iind Since $(\beta,\beta)$ and $(\alpha,\beta+\beta)$ are subsupplementary, by
theorem~4.103(iv) so is $(\alpha+\beta,\beta)$,

\iind and hence by theorem~4.102(ix) so is $(\beta,\alpha+\beta)$.

\iind Since $(\alpha,\beta)$ and $(\beta,\beta)$ are subsupplementary, by
theorem~4.104 and theorem~4.101 $\alpha+(\beta+\beta) = (\alpha+\beta)+\beta
\cong \beta+(\alpha+\beta)$,

\iind so by theorem~4.102(iii) $(\alpha,\beta+(\alpha+\beta))$ is
subsupplementary,

\iind so, since $(\beta,\alpha+\beta)$ is subsupplementary, by theorem~4.103(iv)
so is $(\alpha+\beta,\alpha+\beta)$,

\iind so by theorem~4.102(vii) $\alpha+\beta$ is acute.

\ind This shows that $(2\alpha,2\beta) \subsupp \imp \alpha+\beta \acute$.

This shows that $\forall\alpha,\beta\ (\alpha,\beta \acutes \imp (\alpha+\beta
\acute \iff (2\alpha,2\beta) \subsupp))$. \qed }

\theorem 4.106. (Bisecting an angle)

\item{(i)} $\forall\alpha\ \exists\beta\ (\beta \acute \and 2\beta = \alpha)$

\item{(ii)} $\forall^\text{cl} a,b,c\ (2\cdot\angle abc \cong \full \iff
\angle abc \isright)$

\indentedlayout{

\proof

(i)

Consider any contralinear angle $\alpha\equiv\angle abc$.

\ind By theorem~4.68(i) choose a point $d \from \angle abc$ such that $d \out
ba,bc$ and $\angle adb \cong \angle dbc$.

\ind Then $\angle abd$ and $\angle dbc$ are contralinear angles.

\ind By theorem~2.68 $c \sim_{ba,abc} d$ and $a \sim_{bc,abc} d$,

\ind so $d \in abc$, i.e., $abc=abd$,

\ind and $(\angle abd,\angle dbc)$ is subsupplementary,

\ind so by theorem~4.102(iii) $(\angle abd,\angle abd)$ is subsupplementary,

\ind so by theorem~4.102(vii) $\angle abd$ is acute.

\ind By theorem~2.24(ii) $a \simapart_{bd,abc} c$,

\ind so by theorem~4.100(iv,i) $2\cdot\angle abd \equiv \angle abd+\angle abd =
\angle abd+\angle dbc = \angle abc$.

\ind Thus $\exists\beta\ (\beta \acute \and 2\beta = \alpha)$.

This shows that $\forall\alpha\ \exists\beta\ (\beta \acute \and 2\beta =
\alpha)$.

\medbreak

(ii)

Consider any contralinear points $a,b,c$.

\ind Choose the plane $P \equiv abc$.

\ind Choose a point $a^*$ such that $\B(a,b,a^*)$.

\ind Then $a^* \in ab \liesin P$,

\ind and $c \out ab = a^*b$, so $a,a^* \out bc$,

\ind so $a \simapart_{bc,P} a^*$.

\ind Suppose $2\cdot\angle abc \cong \full$.

\iind By theorem~4.30(i) choose a point $g$ such that $a^* \sim_{bc,P} g$ and
$\angle abc \cong \angle cbg$.

\iind Thus $g \apart b$ and $a \simapart_{bc,P} a^* \sim_{bc,P} g$,

\iind so
$$\eqqalign\quad{
\angle abg &= \angle abc + \angle cbg &\text{by theorem~4.100(i)}\cr
&= \angle abc + \angle abc &\text{by theorem~4.100(iv)}\cr
&\equiv 2\cdot\angle abc &\cr
&\cong \full &\cr
&\cong \angle ab{a^*} &\text{by theorem~4.21(ii) (full angles)}\cr
}$$

\iind so by theorem~4.21(viii) $g \in ab$,

\iind so $bg = ab = ba^*$,

\iind so by theorem~4.30(iii) $\angle cbg \cong \angle cb{a^*}$,

\iind so $\angle abc \cong \angle cbg \cong \angle cb{a^*} \cong \angle{a^*}bc$,

\iind so $\angle abc$ is right.

\ind This shows that $2\cdot\angle abc \cong \angle def \imp \angle abc
\isright$.

\ind Conversely suppose $\angle abc$ is right.

\iind Then $\angle abc \cong \angle{a^*}bc \cong \angle cb{a^*}$,

\iind so
$$\eqqalign\quad{
2\cdot\angle abc &\equiv \angle abc + \angle abc &\cr
&= \angle abc + \angle cb{a^*} &\text{by theorem~4.100(iv)}\cr
&= \angle ab{a^*} &\text{by theorem~4.100(i)}\cr
&\cong \full &\text{by theorem~4.21(ii) (full angles).}\cr
}$$

\ind This shows that $\angle abc \isright \imp 2\cdot\angle abc \cong \full$.

This shows that $\forall^\text{cl} a,b,c\ (2\cdot\angle abc \cong \full \iff
\angle abc \isright)$. \qed }

\subhead{4.12. Points lying on a circle}

\theorem 4.107.

\item{(i)} $\forall a,b,c,d\ (\apart\!(b,c,d) \and \seg ab \cong \seg ac \cong
\seg ad \imp b,c,d \cl)$

\item{(ii)} $\forall P\ \forall a,b,c,d\from P\ (b \apart c \and \seg ab \cong
\seg ac \cong \seg ad \and a \simapart_{bc,P} d \imp c \sim_{ab,P} d)$

\item{(iii)} $\forall P\ \forall a,b,c,d\from P\ (c \apart d \and \seg ab \cong
\seg ac \cong \seg ad \and a \sim_{cd,P} b \imp b \simapart_{ac,P} d \OR b
\simapart_{ad,P} c)$

\item{(iv)} $\forall P\ \forall a,b,b^*,c,d\from P\ (c \apart d \and \seg ab
\cong \seg a{b^*},\seg ac,\seg ad \and \B(b^*,a,b) \and a \simapart_{cd,P} b
\imp b^* \simapart_{cd,P} b)$

\item{(v)} $\forall a,b,c\ (b \apart c \and \seg ab \cong \seg ac \imp
\forall d\from bc\ (\B(b,d,c) \iff \seg ad \shorter \seg ab))$

\item{(vi)} $\forall P\ \forall a,b,c,d,e\from P\ (b \apart c \and \seg ab
\cong \seg ac,\seg ad,\seg ae \and d \simapart_{bc,P} e \imp b \simapart_{de,P}
c)$

\item{(vii)} $\forall P\ \forall a,b,c,d,e\from P\ (b \apart c \and d \apart e
\and \seg ab \cong \seg ac,\seg ad,\seg ae \and d \sim_{bc,P} e \imp b
\sim_{de,P} c)$

\indentedlayout{

\proof

(i) follows immediately from axiom~4.3.

\medbreak

(ii)

Consider any plane $P$ and any points $a,b,c,d\from P$ such that $b \apart c$
and $\seg ab \cong \seg ac \cong \seg ad$ and $a \simapart_{bc,P} d$.

\ind Then $a \apart b,c,d$ and $b \apart d$.

\ind By axiom~4.2 choose a point $a^*$ such that $\B(a,b,a^*)$ and $\seg ab
\cong \seg{a^*}b$.

\ind By theorem~4.47(i) choose the mediator plane $Q$ of $a$ and $a^*$.

\ind By theorem~4.67(iii) $\angle abc$ and $\angle abd$ are acute,

\ind so $\angle abc \smaller \angle{a^*}bc$ and $\angle abd \smaller
\angle{a^*}bd$,

\ind so by theorem~4.24(i) (side-side-side) $\seg ac \shorter \seg{a^*}c$ and
$\seg ad \shorter \seg{a^*}d$,

\ind so by theorem~4.47(iii) $a \sim_Q c,d$.

\ind Since $a \in P$ but $a \out Q$, we have $P \apart Q$,

\ind so since $b \in P,Q$ we have $P \meets Q$,

\ind so choose the line $l$ such that $P \meets_l Q$.

\ind Then by theorem~2.16(ii) $a \sim_{lP} c,d$,

\ind so, since $a \simapart_{bc,P} d$, theorem~2.24(iv) gives $c \sim_{ab,P} d$.

This shows that $\forall P\ \forall a,b,c,d\from P\ (b \apart c \and \seg ab
\cong \seg ac \cong \seg ad \and a \simapart_{bc,P} d \imp c \sim_{ab,P} d)$.

\medbreak

(iii)

Consider any plane $P$ and any points $a,b,c,d\from P$ such that $c \apart d$
and $\seg ab \cong \seg ac \cong \seg ad$ and $a \sim_{cd,P} b$.

\ind Then $a,b \out cd$,

\ind so $a,b \apart c,d$,

\ind so by theorem~4.4(v) (positive line segments) $a \apart b$.

\ind Also, $b,c,d$ are contralinear, so $\apart\!(bc,bd,cd)$;

\ind and $a,c,d$ are contralinear, so $\apart\!(ac,ad,cd)$,

\ind so $ac \meets_a ad$,

\ind so $b \out ac;ad$.

\ind Suppose $b \out ac$.

\iind Then $bc \apart ac$,

\iind so $\apart\!(bc,ac,cd)$,

\iind so by theorem~2.24(i) $a \simapart_{cd,P} b \OR b \simapart_{ac,P} d \OR d
\simapart_{bc,P} a$,

\iind so in fact $b \simapart_{ac,P} d \OR d \simapart_{bc,P} a$.

\iind Suppose $d \simapart_{bc,P} a$.

\iiind Then by part~(ii) $d \sim_{ab,P} c$ and $d \sim_{ac,P} b$,

\iiind so by theorem~2.24(ii) $b \simapart_{ad,P} c$.

\iind This shows that $d \simapart_{bc,P} a \imp b \simapart_{ad,P} c$.

\iind Thus $b \simapart_{ac,P} d \OR b \simapart_{ad,P} c$.

\ind This shows that $b \out ac \imp b \simapart_{ac,P} d \OR b
\simapart_{ad,P} c$.

\ind Similarly, swapping $c$ and $d$ gives $b \out ad \imp b \simapart_{ad,P} c
\OR b \simapart_{ac,P} d$.

\ind Thus $b \simapart_{ac,P} d \OR b \simapart_{ad,P} c$.

This shows that $\forall P\ \forall a,b,c,d\from P\ (c \apart d \and \seg ab
\cong \seg ac \cong \seg ad \and a \sim_{cd,P} b \imp b \simapart_{ac,P} d \OR b
\simapart_{ad,P} c)$.

\medbreak

(iv)

Consider any plane $P$ and any points $a,b,b^*,c,d\from P$ such that $c \apart
d$ and $\seg ab \cong \seg a{b^*},\seg ac,\seg ad$ and $\B(b^*,a,b)$ and $a
\simapart_{cd,P} b$.

\ind Choose a point $e \in cd$ such that $\B(a,e,b)$.

\ind Since $a \out cd$ we have $ab \apart cd$,

\ind so $ab \meets_e cd$.

\ind Also $\B_4(b^*,a,e,b)$, so $\B(b^*,a,e)$ and $\B(b^*,e,b)$,

\ind so $b^* \apart e$,

\ind but $b^* \in ab$, so $b^* \out cd$,

\ind so $b^* \simapart_{cd,P} b$.

This shows that $\forall P\ \forall a,b,b^*,c,d\from P\ (c \apart d \and \seg ab
\cong \seg a{b^*},\seg ac,\seg ad \and \B(b^*,a,b) \and a \simapart_{cd,P} b
\imp b^* \simapart_{cd,P} b)$.

\medbreak

(v)

Consider any points $a,b,c$ such that $b \apart c$ and $\seg ab \cong \seg ac$.

\ind Consider any point $d\from bc$.

\iind By theorem~4.38 choose the midpoint $e$ of $b$ and $c$, giving $\B(b,e,c)$
and $\seg eb \cong \seg ec$.

\iind Choose the line $l \equiv bc$.

\iind Since $d,b,c \in l$ and $b \apart c$, theorem~4.76(v) gives $\seg da
\shorter \seg ba \imp \seg de \shorter \seg be$ and $\seg de \shorter \seg be
\imp \seg da \shorter \seg ba$,

\iind so
$$\eqqalign\quad{
\B(b,d,c) &\iff \seg de \shorter \seg be &\text{by theorem~4.39}\cr
&\iff \seg da \shorter \seg ba &\cr
&\iff \seg ad \shorter \seg ab. &\cr
}$$

\ind This shows that $\forall d\from bc\ (\B(b,d,c) \iff \seg ad \shorter \seg
ab)$.

This shows that $\forall a,b,c\ (b \apart c \and \seg ab \cong \seg ac \imp
\forall d\from bc\ (\B(b,d,c) \iff \seg ad \shorter \seg ab))$.

\medbreak

(vi)

Consider any plane $P$ and any points $a,b,c,d,e\from P$ such that $b \apart c$
and $\seg ab \cong \seg ac,\seg ad,\seg ae$ and $d \simapart_{bc,P} e$.

\ind Now, $d,e \out bc$,

\ind so $\apart\!(b,c,d,e)$,

\ind so by part~(i) $b,d,e$ and $c,d,e$ are contralinear,

\ind so $b,c \out de$.

\ind Choose a point $f\from bc$ such that $\B(d,f,e)$.

\ind Since $d \apart e$ and $f \in de$, part~(v) gives $\seg af \shorter
\seg ad \cong \seg ab$,

\ind so, since $b \apart c$ and $f \in bc$, part~(v) gives $\B(b,f,c)$.

\ind Thus $b \simapart_{de,P} c$.

This shows that $\forall P\ \forall a,b,c,d,e\from P\ (b \apart c \and \seg ab
\cong \seg ac,\seg ad,\seg ae \and d \simapart_{bc,P} e \imp b \simapart_{de,P}
c)$.

\medbreak

(vii)

Consider any plane $P$ and any $a,b,c,d,e\from P$ such that $b \apart c$ and $d
\apart e$ and $\seg ab \cong \seg ac,\seg ad,\seg ae$ and $d \sim_{bc,P} e$.

\ind Then $d,e \out bc$,

\ind so $\apart\!(b,c,d,e)$,

\ind so by theorem~4.107(i) $b,d,e$ and $c,d,e$ are contralinear,

\ind so $b,c \out de$,

\ind so $b \sim_{de,P} c \OR b \simapart_{de,P} c$.

\ind But by part~(vi) $b \simapart_{de,P} c \imp d \simapart_{bc,P} e$,

\ind so in fact $b \sim_{de,P} c$.

This shows that $\forall P\ \forall a,b,c,d,e\from P\ (b \apart c \and d \apart
e \and \seg ab \cong \seg ac,\seg ad,\seg ae \and d \sim_{bc,P} e \imp b
\sim_{de,P} c)$. \qed }

\subhead{4.13. The ordered abelian group $\Cal P_{0,1}(l)$ on the points of a
line} We shall define an order relation and an addition function on the points
of a line, to obtain an ordered abelian group (oag) with halves. As usual with
an oag, we can define a function $\rat\cdot$ from dyadic rationals to the points
of the line, but cannot extend it to all rationals.

Given a line $l$ choose a point $0\in l$.

\defn Define a function $+:points(l)\times points(l) \to points(l)$ by
$$ \forall a,b\from l\ a+b \equiv f_0^b(a). $$
(Recall the notation $f_a^{a'}$ for autometries in theorem~4.85.)

\defn Define a function $-:points(l)\to points(l)$ by
$$ \forall a\from l\ -a \equiv f_a^0(0). $$
Define $a - b \equiv a + (-b)$.

\defn For any integer $n$ and point $a\from l$, define $na \from l$ by
$$\eqalign{
0a &\equiv 0 \cr
\forall n:\Z^{\ge0}\ (n+1)a &\equiv na+a \cr
\forall n:\Z^+\ (-n)a &\equiv -(na).
}$$

\theorem 4.108. For any line $l$, and any point $0 \in l$,

\item{(i)} $\forall a\from l\ f_a^a = id_{points(l)}$

\item{(ii)} $\forall a\from l\ f_0^{-a} = f_a^0 = (f_0^a)\inv$

\item{(iii)} $\forall a,b\from l\ f_0^{a+b} = f_0^b \circ f_0^a$

\item{(iv)} $\forall a,b,c\from l\ \seg ab \cong \seg{(a+c)}{(b+c)}$

\item{(v)} $\forall a\from l\ a+0 = a = 0+a$

\item{(vi)} $\forall a,b\from l\ a+b = b+a$

\item{(vii)} $\forall a,b,c\from l\ a+(b+c)=(a+b)+c$

\item{(viii)} $\forall a\from l\ a-a = 0$.

\indentedlayout{

\proof

(i)

Consider any point $a\from l$.

\ind $f_a^a$ and $id_{points(l)}$ are both autometries on $l$,

\ind with $f_a^a(a) = a = id_{points(l)}(a)$,

\ind so by theorem~4.85 $f_a^a = id_{points(l)}$.

This shows that $\forall a\from l\ f_a^a = id_{points(l)}$.

\medbreak

(ii)

For any point $a \from l$.

\ind Now $f_0^{-a}(0) = -a \equiv f_a^0(0)$,

\ind so by theorem~4.85 $f_0^{-a} = f_a^0$.

\ind Also $(f_a^0 \circ f_0^a)(0) = f_a^0(a) = 0$
and $(f_0^a \circ f_a^0)(a) = f_0^a(0) = a$,

\ind so by theorem~4.85 $f_a^0 \circ f_0^a = id_{points(l)}$ and
$f_0^a \circ f_a^0 = id_{points(l)}$,

\ind so $f_a^0 = (f_0^a)\inv$.

This shows that $\forall a\from l\ f_0^{-a} = f_a^0 = (f_0^a)\inv$.

\medbreak

(iii)

Consider any points $a,b \from l$.

\ind $f_0^{a+b}$ and $f_0^b \circ f_0^a$ are both autometries on $l$,

\ind with $f_0^{a+b}(0) = a+b \equiv f_0^b(a) = (f_0^b \circ f_0^a)(0)$.

\ind Thus by theorem~4.85 $f_0^{a+b} = f_0^b \circ f_0^a$.

This shows that $\forall a,b\from l\ f_0^{a+b} = f_0^b \circ f_0^a$.

\medbreak

(iv)

Consider any points $a,b,c\from l$.

\ind Then $a+c \equiv f_0^c(a)$ and $b+c \equiv f_0^c(b)$,

\ind so, since $f_0^c$ is an isometry, $\seg ab \cong \seg{(a+c)}{(b+c)}$.

This shows that $\forall a,b,c\from l\ \seg ab \cong \seg{(a+c)}{(b+c)}$.

\medbreak

(v)

Consider any point $a \from l$.

\ind By part~(i) $a+0 \equiv f_0^0(a) = a$.

\ind Also $0+a \equiv f_0^a(0) = a$.

This shows that $\forall a\from l\ a+0 = a = 0+a$.

\medbreak

(vi)

Consider any points $a,b \from l$.

\ind Suppose $a=0$.

\iind Then by part~(v) $a+b = b = b+a$.

\ind This shows that $a=0 \imp a+b = b+a$.

\ind Similarly $b=0 \imp a+b = b+a$.

\ind Suppose $a \apart 0$ and $b \apart 0$.

\iind By parts~(iv,v) $\seg 0a \cong \seg b{(a+b)}$ and
$\seg 0b \cong \seg a{(b+a)}$.

\iind Also, since $a+b \equiv f_0^b(a)$, where $f_0^b$ is an autometry,
$\T(0,a,b,a+b)$,

\iind and since $b+a \equiv f_0^a(b)$, where $f_0^a$ is an autometry,
$\T(0,b,a,b+a)$.

\iind Also $a \sim_{0l} b \OR a \simapart_{0l} b$.

\iind Suppose $a \sim_{0l} b$.

\iiind Then by theorem~2.27(ix) $\T(0,a,0,b)$,

\iiind so by theorem~2.27(v) $\T(0,a,a,b+a)$,

\iiind so by theorem~2.27(viii) $\B(0,a,b+a)$.

\iiind Similarly $\B(0,b,a+b)$.

\iiind Thus $a+b \sim_0 b \sim_0 a \sim_0 b+a$.

\iiind From $\B(a+b,b,0)$ and $\B(0,a,b+a)$ and
$\seg{(a+b)}b \cong \seg 0a$ and $\seg b0 \cong \seg a{(b+a)}$, theorem~4.7(iv)
(addition of line segments) gives $\seg{(a+b)}0 \cong \seg 0{(b+a)}$.

\iiind Hence by theorem~4.3(iv) $a+b = b+a$.

\iind This shows that $a \sim_{0l} b \imp a+b = b+a$.

\iind Suppose $a \simapart_{0l} b$.

\iiind Then $\B(a,0,b)$,

\iiind so $a \sim_b 0$,

\iiind so by theorem~2.27(ix) $\T(b,a,b,0)$, so by theorem~2.27(ii)
$\T(a,b,0,b)$,

\iiind so since $\T(0,b,a,b+a)$ theorem~2.27(v) gives $\T(a,b,a,b+a)$,

\iiind so by theorem~2.27(ix) $b \sim_a b+a$.

\iiind Since $\seg ab \cong \seg ba$ and $\seg a{(b+a)} \cong \seg b0$
theorem~4.5(ii) (subtraction of line segments) gives $\seg b{(b+a)} \cong \seg
a0$,

\iiind so $\seg b{(a+b)} \cong \seg b{(b+a)}$.

\iiind Since $\T(0,b,a,b+a)$ theorem~4.9(ii) gives $\T(0,a,b,b+a)$,

\iiind and so since $\T(0,a,b,a+b)$ theorem~2.27(iv,v) gives $\T(b,a+b,b,b+a)$,

\iiind so by theorem~2.27(ix) $a+b \sim_b b+a$.

\iiind Hence by theorem~4.3(iv) $a+b = b+a$.

\iind This shows that $a \simapart_{0l} b \imp a+b = b+a$.

\iind Thus in both cases $a+b = b+a$.

\ind This shows that $a \apart 0 \and b \apart 0 \imp a+b = b+a$.

\ind Hence by theorem~0.1 $a+b = b+a$.

This shows that $\forall a,b\from l\ a+b = b+a$.

\medbreak

(vii)

Consider any points $a,b,c\from l$.

\ind By part~(iii) $f_0^{b+c} \circ f_0^a = f_0^c \circ f_0^b \circ f_0^a
= f_0^c \circ f_0^{a+b}$,

\ind so $a+(b+c) \equiv f_0^{b+c}(a) = (f_0^{b+c} \circ f_0^a)(0) =
(f_0^c \circ f_0^{a+b})(0) = f_0^c(a+b) = (a+b)+c$.

This shows that $\forall a,b,c\from l\ a+(b+c)=(a+b)+c$.

\medbreak

(viii)

Consider any point $a \from l$.

\ind By part~(ii) $a-a \equiv f_0^{-a}(a) = f_a^0(a) = 0$.

This shows that $\forall a\from l\ a-a = 0$. \qed }

\medbreak\f
Now, given a line $l$, choose a second point $1 \from l$ such that $0 \apart 1$.

\defn Define an order relation on $points(l)$, dependent on the points $0,1$, by
$$ \forall a,b\from l\ (a < b \iff \T(0,1,a,b)). $$
As usual define $\le$ by $\forall a,b\from l\ (a \le b \iff \NOT\, b < a)$.

\theorem 4.109. For any line $l$ and any separate points $0,1\from l$,

\item{(i)} $(points(l),=,\apart,<,\le,<)$ is a linearly ordered set,

\item{(ii)} $\forall a,b,c\from l\ (\B(a,b,c) \iff a < b < c \OR a > b > c)$

\item{(iii)} $\forall a,b,c\from l\ (a \sim_c b \iff c < a,b \OR c > a,b)$

\item{(iv)} $\forall a,b,c,d\from l\ (\T(a,b,c,d) \iff (a < b \and c < d) \OR
(a > b \and c > d))$

\item{(v)} $\forall a,b\from l\ (0 \le a,b \imp (a < b \iff \seg 0a \shorter
\seg 0b))$

\item{(vi)} $\forall a,b,c\from l\ (a \le b \imp (c \in \seg ab \iff a \le c
\le b))$

\indentedlayout{

\proof

Consider any line $l$ and any separate points $0,1\from l$, defining the
relation $<$ on $points(l)$.

\ind (i)

\ind Consider any points $a,b\from l$.

\iind Theorem~2.27(vii) gives $\NOT(\T(a,b,0,1) \and \T(b,a,0,1))$,

\iind so by theorem~2.27(iv) $\NOT(\T(0,1,a,b) \and \T(0,1,b,a))$,

\iind i.e., $\NOT(a < b \and b < a)$.

\ind This shows that $\forall a,b\from l\ \NOT(a < b \and b < a)$.

\ind Consider any points $a,b,c\from l$ such that $a < c$.

\iind Then $\T(0,1,a,c)$,

\iind so by theorem~2.27(i) $a \apart c$,

\iind so by theorem~2.23(ix) $c \sim_a b \OR a \sim_c b$.

\iind Suppose $c \sim_a b$.

\iiind By theorem~2.27(ix) $\T(a,c,a,b)$,

\iiind so by theorem~2.27(v) $\T(0,1,a,b)$,

\iiind so $a < b$.

\iind This shows that $c \sim_a b \imp a < b$.

\iind Suppose $a \sim_c b$.

\iiind By theorem~2.27(ix) $\T(c,a,c,b)$,

\iiind so by theorem~2.27(ii) $\T(a,c,b,c)$,

\iiind so by theorem~2.27(v) $\T(0,1,b,c)$,

\iiind so $b < c$.

\iind This shows that $a \sim_c b \imp b < c$.

\iind Thus $a < b \OR b < c$.

\ind This shows that $\forall a,b,c\from l\ (a < c \imp a < b \OR b < c)$.

\ind Consider any points $a,b \from l$.

\iind Suppose $a \apart b$.

\iiind By theorem~2.27(vi) $\T(0,1,a,b) \OR \T(1,0,a,b)$,

\iiind so by theorem~2.27(ii) $\T(0,1,a,b) \OR \T(0,1,b,a)$,

\iiind so $a < b \OR b < a$.

\iind This shows that $a \apart b \imp a < b \OR b < a$.

\iind Suppose $a < b \OR b < a$.

\iiind Then $\T(0,1,a,b) \OR \T(0,1,b,a)$,

\iiind so by theorem~2.27(i) $a \apart b$.

\iind This shows that $a < b \OR b < a \imp a \apart b$.

\ind This shows that $\forall a,b\from l\ (a \apart b \iff a < b \OR b < a)$.

\ind Consider any points $a,b \from l$.

\iind Then
$a = b \iff \NOT(a \apart b) \iff \NOT(a < b \OR b < a) \iff \NOT\,a < b \and
\NOT\,b < a \iff b \le a \and a \le b$.

\ind This shows that $\forall a,b\from l\ (a = b \iff a \le b \and b \le a)$.

\ind Thus $(points(l),=,\apart,<,\le,<)$ is a linearly ordered set.

\medbreak

\ind (ii)

\ind Consider any points $a,b,c\from l$.

\iind Suppose $\B(a,b,c)$.

\iiind By theorem~2.27(viii) $\T(a,b,b,c)$.

\iiind Suppose $a < b$.

\iiiind Then $\T(0,1,a,b)$,

\iiiind so by theorem~2.27(v) $\T(0,1,b,c)$,

\iiiind so $b < c$.

\iiind This shows that $a < b \imp b < c$.

\iiind Similarly $a > b \imp b > c$.

\iiind Since $a \apart b$ it follows that $a < b < c \OR a > b > c$.

\iind This shows that $\B(a,b,c) \imp a < b < c \OR a > b > c$.

\iind Conversely suppose $a < b < c$.

\iiind Then $\T(0,1,a,b)$ and $\T(0,1,b,c)$,

\iiind so by theorem~2.27(iv,v) $\T(a,b,b,c)$,

\iiind so by theorem~2.27(viii) $\B(a,b,c)$.

\iind This shows that $a < b < c \imp \B(a,b,c)$.

\iind Similarly $a > b > c \imp \B(a,b,c)$.

\iind Thus $a < b < c \OR a > b > c \imp \B(a,b,c)$.

\ind This shows that $\forall a,b,c\from l\ (\B(a,b,c) \iff a < b < c \OR a > b
> c)$.

\medbreak

\ind (iii)

\ind Consider any points $a,b,c \from l$.

\iind Suppose $a \sim_c b$.

\iiind Choose a point $d$ such that $\B(d,c,a)$ and $\B(d,c,b)$.

\iiind Then $d \in l$ and, by part~(ii), $d < c < a \OR d > c > a$ and
$d < c < b \OR d > c > b$,

\iiind so $c < a,b \OR c > a,b$.

\iind This shows that $a \sim_c b \imp c < a,b \OR c > a,b$.

\iind Conversely suppose $c < a,b$.

\iiind Then $c \apart a$,

\iiind so choose a point $d$ such that $\B(d,c,a)$.

\iiind Then $d \in l$,

\iiind and by part~(ii) $d < c < a$,

\iiind so $d < c < b$,

\iiind so by part~(ii) $\B(d,c,b)$,

\iiind so $a \sim_c b$.

\iind This shows that $c < a,b \imp a \sim_c b$.

\iind Similarly $c > a,b \imp a \sim_c b$.

\ind This shows that $\forall a,b,c\from l\ (a \sim_c b \iff c < a,b \OR c >
a,b)$.

\medbreak

\ind (iv)

\ind Consider any points $a,b,c,d\from l$.

\iind Suppose $\T(a,b,c,d)$.

\iiind By theorem~2.27(i) $a \apart b$,

\iiind so $a < b \OR b < a$.

\iiind If $a < b$ then $\T(0,1,a,b)$, so by theorem~2.27(v) $\T(0,1,c,d)$, so
$c < d$.

\iiind If $b < a$ then $\T(0,1,b,a)$, so by theorem~2.27(ii,v) $\T(0,1,d,c)$, so
$d < c$.

\iiind Thus $(a < b \and c < d) \OR (a > b \and c > d)$.

\iind This shows that $\T(a,b,c,d) \imp (a < b \and c < d) \OR (a > b \and c >
d)$.

\iind Conversely suppose $a < b$ and $c < d$.

\iiind Then $\T(0,1,a,b)$ and $\T(0,1,c,d)$,

\iiind so by theorem~2.27(iv,v) $\T(a,b,c,d)$.

\iind This shows that $a < b \and c < d \imp \T(a,b,c,d)$.

\iind Similarly $a > b \and c > d \imp \T(a,b,c,d)$.

\ind This shows that $\forall a,b,c,d\from l\ (\T(a,b,c,d) \iff (a < b \and c <
d) \OR (a > b \and c > d))$.

\medbreak

\ind (v)

\ind Consider any points $a,b\from l$ such that $0 \le a,b$.

\iind Suppose $a < b$.

\iiind Then $0 \le a < b$, so $0 \apart b$,

\iiind so by theorem~4.4(v) $0 \apart a \OR \seg 0a \shorter \seg 0b$.

\iiind Suppose $0 \apart a$.

\iiiind Then $0 < a < b$,

\iiiind so by part~(ii) $\B(0,a,b)$,

\iiiind so by theorem~4.3(ii) $\seg 0a \shorter \seg 0b$.

\iiind This shows that $0 \apart a \imp \seg 0a \shorter \seg 0b$.

\iiind Thus in either case $\seg 0a \shorter \seg 0b$.

\iind This shows that $a < b \imp \seg 0a \shorter \seg 0b$.

\iind Conversely suppose $\seg 0a \shorter \seg 0b$.

\iiind By theorem~4.4(i) $0 \apart b$,

\iiind so $0 < b$,

\iiind so $0 < a \OR a < b$.

\iiind Suppose $0 < a$.

\iiiind Then by part~(iii) $a \sim_0 b$,

\iiiind so by theorem~4.3(v) $\B(0,a,b)$,

\iiiind so by part~(ii) $a < b$.

\iiind This shows that $0 < a \imp a < b$.

\iiind Thus in either case $a < b$.

\iind This shows that $\seg 0a \shorter \seg 0b \imp a < b$.

\ind This shows that $\forall a,b\from l\ (0 \le a,b \imp (a < b \iff \seg 0a
\shorter \seg 0b))$.

\medbreak

\ind (vi)

\ind Consider any points $a,b,c\from l$ such that $a \le b$.

\iind Then
$$\eqqalign\quad{
c \out \seg ab &\iff a \sim_c b &\text{by theorem~2.40(iii)} \cr
&\iff c < a,b \OR a,b < c &\text{by part~(iii)} \cr
&\iff c < a \OR b < c &\text{since $a \le b$,} \cr
}$$

\iind so $c \in \seg ab \iff a \le c \le b$.

\ind This shows that $\forall a,b,c\from l\ (a \le b \imp (c \in \seg ab \iff a
\le c \le b))$.

This proves the theorem. \qed }

\theorem 4.110. For any line $l$ and any separate points $0,1\from l$,

\item{(i)} $\forall a,b,c\from l\ (a < b \iff a+c < b+c)$

\item{(ii)} $\forall a,b,c\from l\ (a = b \iff a+c = b+c)$

\item{(iii)} $\forall a\from l\ \exists b\from l\ b+b=a$

\indentedlayout{

\proof

Consider any line $l$ and any separate points $0,1\from l$, defining the
relation $<$ on $points(l)$.

\ind (i)

\ind Consider any points $a,b,c \from l$.

\iind Suppose $a < b$.

\iiind Then $\T(0,1,a,b)$.

\iiind Also $\T(a,b,f_0^c(a),f_0^c(b))$, i.e., $\T(a,b,a+c,b+c)$.

\iiind So by theorem~2.27(v) $\T(0,1,a+c,b+c)$,

\iiind so $a+c < b+c$.

\iind This shows that $a < b \imp a+c < b+c$.

\iind Conversely suppose $a+c < b+c$.

\iiind Then $\T(0,1,a+c,b+c)$.

\iiind Also $\T(0,1,f_0^c(0),f_0^c(1))$, i.e., $\T(0,1,c,1+c)$,

\iiind so by theorem~2.27(iv,v) $\T(c,1+c,a+c,b+c)$,

\iiind so by theorem~4.84(v) $\T(0,1,a,b)$,

\iiind i.e., $a < b$.

\iind This shows that $a+c < b+c \imp a < b$.

\ind This shows that $\forall a,b,c\from l\ (a < b \iff a+c < b+c)$.

\medbreak

\ind (ii) follows from part~(i).

\medbreak

\ind (iii)

\ind Consider any point $a\from l$.

\iind By theorem~4.38(iii) choose the midpoint $b$ of $0$ and $a$.

\iind Then $b \in \seg 0a$ and $\seg 0b \cong \seg ba$,

\iind so by theorem~2.40(i) $b \in l$.

\iind Choose the point $c \equiv b+b = f_0^b(b)$;

\iind thus $\seg 0b \cong \seg bc$.

\iind Suppose $a \apart 0$.

\iiind By theorem~4.38(i) $\B(0,b,a)$,

\iiind so $b \apart 0$.

\iiind Suppose $0 < b$.

\iiiind By part~(i) $0 < b < b+b = c$,

\iiiind so by theorem~4.109(ii) $\B(0,b,c)$,

\iiiind so $a \sim_b c$,

\iiiind so by theorem~4.3(iv) $a=c$.

\iiind This shows that $0 < b \imp a=c$.

\iiind Similarly $b < 0 \imp a=c$.

\iiind So $a=c$.

\iind This shows that $a \apart 0 \imp a=c$.

\iind Suppose $a = 0$.

\iiind Then $b \in \seg 00$,

\iiind so by theorem~2.40(vi) $b=0$,

\iiind so $c = b+b = 0 = a$.

\iind This shows that $a = 0 \imp a = c$.

\iind Thus by theorem~0.1 $a = c = b+b$,

\iind so $\exists b\from l\ b+b=a$.

\ind This shows that $\forall a\from l\ \exists b\from l\ b+b=a$.

This proves the theorem. \qed }

\theorem 4.111. For any line $l$ and any separate points $0,1\from l$,

\item{(i)} $\forall a,b,c,d\from l\ (a \le b \and c \le d \imp (\seg ab
\shorter \seg cd \iff b-a < d-c))$

\item{(ii)} $\forall a,b,c,d\from l\ (\T(a,b,c,d) \imp (\seg ab \cong
\seg cd \iff b-a = d-c))$

\item{(iii)} $\forall a,b,c,d,e,f\from l\ (\T(a,b,c,d) \and \T(a,b,e,f) \imp
(\seg ab + \seg cd \cong \seg ef \iff (b-a) + (d-c) = f-e))$

\item{(iv)} $\forall n:\Z^+\; \forall a,b,c,d\from l\ (\T(a,b,c,d)
\imp (n\cdot\seg ab \cong \seg cd \iff n(b-a) = d-c))$

\indentedlayout{

\proof

Consider any line $l$ and any separate points $0,1\from l$, defining the
relation $<$ on $points(l)$.

\ind (i)

\ind Consider any points $a,b,c,d$ such that $a \le b$ and $c \le d$.

\iind By theorem~4.110(i) and theorem~4.108(viii), $0 \le b-a, d-c$,

\iind so
$$\eqqalign\quad{
\seg ab \shorter \seg cd
&\iff \seg 0{(b-a)} \shorter \seg 0{(d-c)} &\text{by theorem~4.108(iv)}\cr
&\iff b-a < d-c &\text{by theorem~4.109(v).}\cr
}$$

\ind This shows that $\forall a,b,c,d\from l\ (a \le b \and c \le d \imp (\seg
ab \shorter \seg cd \iff b-a < d-c))$.

\medbreak

\ind (ii)

\ind Consider any points $a,b,c,d\from l$ such that $\T(a,b,c,d)$.

\iind By theorem~4.109(iv) $(a < b \and c < d) \OR (a > b \and c > d)$.

\iind Suppose $a < b$ and $c < d$.

\iiind By contraposing part~(i), $\seg ab \longereq \seg cd \iff b-a \ge d-c$

\iiind and similarly $\seg cd \longereq \seg ab \iff d-c \ge b-a$,

\iiind so $\seg ab \cong \seg cd \iff b-a = d-c$.

\iind This shows that $a < b \and c < d \imp (\seg ab \cong \seg cd \iff b-a =
d-c)$.

\iind Similarly $a > b \and c > d \imp (\seg ab \cong \seg cd \iff b-a = d-c)$.

\iind Thus in either case $\seg ab \cong \seg cd \iff b-a = d-c$.

\ind This shows that $\forall a,b,c,d\from l\ (\T(a,b,c,d) \imp (\seg ab \cong
\seg cd \iff b-a = d-c))$.

\medbreak

\ind (iii)

\ind Consider any points $a,b,c,d,e,f\in l$ such that $\T(a,b,c,d)$ and
$\T(a,b,e,f)$.

\iind Now $\seg ab + \seg cd \equiv \seg ag$, where $g$ is the point such that
$\B(a,b,g)$ and $\seg cd \cong \seg bg$.

\iind By theorem~2.27(viii) $\T(a,b,b,g)$,

\iind so by theorem~2.27(iv,v) $\T(c,d,b,g)$.

\iind Hence by part~(ii) $d-c = g-b$,

\iind so $(b-a)+(d-c) = g-a$.

\iind Also $b \sim_a g$, so by theorem~2.27(ix) $\T(a,b,a,g)$,

\iind so by theorem~2.27(iv,v) $\T(a,g,e,f)$.

\iind Then by part~(ii) $\seg ab + \seg cd \cong \seg ef \iff \seg ag \cong \seg
ef \iff g-a = f-e \iff (b-a) + (d-c) = f-e$.

\ind This shows that $\forall a,b,c,d,e,f\from l\ (\T(a,b,c,d) \and \T(a,b,e,f)
\imp (\seg ab + \seg cd \cong \seg ef \iff (b-a) + (d-c) = f-e))$.

\medbreak

\ind (iv)

\ind Consider any points $a,b\in l$.

\iind Define an inductive hypothesis $P_n$, for any $n:\Z^+$, as \newline
$\forall c,d \from l\ (\T(a,b,c,d) \imp (n\cdot\seg ab \cong \seg cd \iff n(b-a)
= d-c))$.

\iind Then $P_1$ holds by part~(ii).

\iind Consider any $n:\Z^+$ such that $P_n$ holds.

\iiind Consider any points $c,d\from l$ such that $\T(a,b,c,d)$.

\iiiind By theorem~4.97 choose a point $e$ such that $n \cdot \seg ab \equiv
\seg ae$ and $b \sim_a e$.

\iiiind Then $(n+1)\cdot\seg ab \equiv n\cdot\seg ab + \seg ab \equiv \seg ae +
\seg ab$.

\iiiind By theorem~2.27(ix) $\T(a,b,a,e)$,

\iiiind so by theorem~2.27(iv,v) $\T(a,e,a,b)$ and $\T(a,e,c,d)$.

\iiiind Then
$$\eqqalign\quad{
(n+1)\cdot\seg ab \cong \seg cd &\iff \seg ae + \seg ab \cong \seg cd &\cr
&\iff (e-a) + (b-a) = d-c &\text{by part~(iii)} \cr
&\iff n(b-a) + (b-a) = d-c &\text{by $P_n$}\cr
&\iff (n+1)(b-a) = d-c. &\cr
}$$

\iiind This shows that $\forall c,d\from l\ (\T(a,b,c,d) \imp ((n+1)\cdot\seg
ab \cong \seg cd \iff (n+1)(b-a) = d-c))$, i.e., $P_{n+1}$.

\iind This shows that $\forall n:\Z^+\ (P_n \imp P_{n+1})$.

\iind Hence by induction $\forall n:\Z^+\ P_n$.

\ind This shows that $\forall n:\Z^+\; \forall a,b,c,d\from l\ (\T(a,b,c,d)
\imp (n\cdot\seg ab \cong \seg cd \iff n(b-a) = d-c))$.

This proves the theorem. \qed }

\defn For any line $l$ and any separate points $0,1\from l$,
define $\Cal P_{0,1}(l) \equiv (points(l),\,\allowbreak{=,}\,
\allowbreak{\apart,}\,\allowbreak{<,}\,\allowbreak{\le,}\,\allowbreak{0,}\,
\allowbreak{+,}\,\allowbreak{-})$.

\theorem 4.112. For any line $l$ and any separate points $0,1\from l$, $\Cal
P_{0,1}(l)$ is an oag with halves, with $0 < 1$.

\indentedlayout{

\proof

Consider any line $l$ and any separate points $0,1\from l$.

\ind Theorem~4.109(i) says that $(points(l),=,\apart,<,\le,<)$ is a linearly
ordered set.

\ind Theorem~4.108(v--viii) give oag conditions~($\alpha$--$\delta$).

\ind Theorem~4.110(i) gives oag condition~($\epsilon$).

\ind Thus $\Cal P_{0,1}(l)$ is an oag.

\ind By theorem~4.110(iii) $\Cal P_{0,1}(l)$ has halves.

\ind It is immediate that $0 < 1$.

This proves the theorem. \qed }

\defn Recall the oag of dyadic rational numbers, $\Cal D \equiv
(\D,=,\apart,<,\le,0,+,-)$, defined in \S0.10. Given a line $l$ and separate
points $0,1\from l$, theorem~0.15 says that there exists a unique oag
homomorphism $\rat\cdot:\Cal D\to\Cal P_{0,1}(l)$ such that $\rat 1 = 1$; this
is in fact a monomorphism, called the \i{induced} monomorphism.

\theorem 4.113. For any line $l$ and separate points $0,1\from l$,
$$ \forall q:\D\ (q \ne 0 \imp \forall n:\Z^+\ n\cdot \seg 0{\rat q}
\equiv \seg 0{\rat{nq}}). $$

\indentedlayout{

\proof

Consider any line $l$ and any separate points $0,1\from l$.

\ind Consider any nonzero $q:\D$ and any positive integer $n$.

\iind Then $\rat q \apart 0$,

\iind so by theorem~4.97 choose a point $d$ such that $n\cdot\seg 0{\rat q}
\equiv \seg 0d$ and $\rat q \sim_0 d$.

\iind Then $\rat q, d \in l$ and by theorem~2.27(ix) $\T(0,\rat q,0,d)$,

\iind so by theorem~4.111(v) $n(\rat q - 0) = d-0$,

\iind so $d = \rat{nq}$,

\iind i.e., $n\cdot\seg 0{\rat q} \equiv \seg 0{\rat{nq}}$.

\ind This shows that $\forall q:\D\ (q \ne 0 \imp \forall n:\Z^+\ n\cdot \seg
0{\rat q} \equiv \seg 0{\rat{nq}})$.

This proves the theorem. \qed }

\theorem 4.114. For any lines $l,l'$, and separate points $0,1\from l$ and
separate points $0',1'\from l'$, then any isometry $f$ from $l$ to $l'$ such
that $f(0) = 0'$ and $f(1) = 1'$

\item{(i)} is an oag isomorphism from $\Cal P_{0,1}(l)$ to $\Cal
P_{0',1'}(l')$,

\item{(ii)} satisfies $f \circ \rat\cdot = \rat\cdot'$ (where $\rat\cdot:\Cal
D\to\Cal P_{0,1}(l)$ and $\rat\cdot':\Cal D\to\Cal P_{0',1'}(l')$ are the
induced monomorphisms).

\indentedlayout{

\proof

Consider any lines $l,l'$, points $0,1,0',1'$, and isometry $f$ as stated.

\ind (i)

\ind For any $a,b\from l$, $f(a) < f(b) \iff \T(0',1',f(a),f(b)) \iff
\T(0,1,a,b) \iff a < b$.

\ind Consider any points $a,b\from l$.

\iind Then $a+b \equiv f_0^b(a)$ and $f(a)+f(b) = f_{0'}^{f(b)}(f(a))$, where
$f_0^b$ and $f_{0'}^{f(b)}$ are autometries given by theorem~4.85.

\iind Define $g \equiv f\inv \circ f_{0'}^{f(b)} \circ f: points(l) \to
points(l)$.

\iind Then $g$ is an isometry from $l$ to $l$.

\iind Consider any points $c,d\from l$.

\iiind Since $f_{0'}^{f(b)}$ is an autometry, $\T(f(c),f(d),f_{0'}^{f(b)}(f(c)),
f_{0'}^{f(b)}(f(d)))$,

\iiind so, since $f$ is an isometry, $\T(c,d,g(c),g(d))$.

\iind This shows that $\forall c,d\from l\ \T(c,d,g(c),g(d))$.

\iind Thus $g$ is an autometry on $l$.

\iind We also have $g(0) = f\inv(f_{0'}^{f(b)}(0')) = f\inv(f(b)) = b$.

\iind Thus by theorem~4.85 $g = f_0^b$,

\iind so $f_{0'}^{f(b)} \circ f = f \circ f_0^b$,

\iind so $f(a+b) = f(f_0^b(a)) = f_{0'}^{f(b)}(f(a)) = f(a)+f(b)$.

\ind This shows that $\forall a,b \from l\ f(a+b) = f(a)+f(b)$.

\ind Thus $f:\Cal P_{0,1}(l) \to \Cal P_{0',1'}(l')$ is a monomorphism.

\ind By theorem~4.84(ii) $f$ is a positive bijection.

\ind So $f$ is in fact an isomorphism.

\medbreak

\ind (ii)

\ind $f \circ \rat\cdot:\Cal D\to\Cal P_{0',1'}(l')$ is a monomorphism, with $(f
\circ \rat\cdot)(1) = f(1) = 1' = \rat 1'$,

\ind so by theorem~0.15 $f \circ \rat\cdot = \rat\cdot'$.

This proves the theorem. \qed }

\theorem 4.115.

\item{(i)} For any line $l$ and points $0,1,1'\from l$ such that $1 \sim_0 1'$,
$id:\Cal P_{0,1}(l) \to \Cal P_{0,1'}(l)$ is an oag isomorphism (where $id$ is
the identity function on $points(l)$).

\item{(ii)} For any lines $l,l'$, and separate points $0,1\from l$ and
separate points $0',1'\from l'$, $\Cal P_{0,1}(l)$ is isomorphic to $\Cal
P_{0',1'}(l')$.

\indentedlayout{

\proof

(i)

Consider any line $l$ and points $0,1,1'\from l$ such that $1 \sim_0 1'$.

\ind Then $\Cal P_{0,1}(l) \equiv (points(l), =, \apart, <, \le, 0, +, -)$
and $\Cal P_{0,1'}(l) \equiv (points(l), {=,} {\apart,} {<',} \allowbreak \le',
\allowbreak 0, +, -)$. (Note that the two oags have the same $+$ and $-$
functions.)

\ind The function $id:points(l)\to points(l)$ is positively bijective.

\ind By theorem~2.27(ix) $\T(0,1,0,1')$,

\ind so by theorem~2.27(iv,v) $\forall a,b\from l\ (a < b \iff \T(0,1,a,b) \iff
\T(0,1',a,b) \iff a <' b)$.

\ind Thus $id:\Cal P_{0,1}(l) \to \Cal P_{0,1'}(l)$ is an oag isomorphism.

This proves part~(i).

\medbreak

(ii)

Consider any lines $l,l'$, and separate points $0,1\from l$ and separate points
$0',1'\from l'$.

\ind By theorem~4.3(iv) choose the point $1^*$ such that $1^* \sim_0 1'$ and
$\seg{0'}{1^*} \cong \seg 01$.

\ind By theorem~4.84(i) choose the isometry $f$ from $l$ to $l'$ such that $f(0)
= 0'$ and $f(1) = 1^*$.

\ind By theorem~4.114(i) $f:\Cal P_{0,1}(l)\to\Cal P_{0',1^*}(l')$ is an oag
isomorphism.

\ind By part~(i) $id:\Cal P_{0',1^*}(l')\to\Cal P_{0',1'}(l')$ is an oag
isomorphism.

\ind So $f = id \circ f:\Cal P_{0,1}(l)\to\Cal P_{0',1'}(l')$ is an oag
isomorphism.

This proves part~(ii). \qed }

\theorem 4.116. For any incidence-order-congruence geometries
$\G\equiv\iocgeom{}$ and $\G'\equiv\iocgeom{'}$, any lines $l:\L$ and $l':\L'$,
and any separate points $0,1\from l$ and separate points $0',1'\from l'$, any
function $f:points(l)\to points(l')$ is an oag homomorphism $\Cal
P_{0,1}(l)\to\Cal P_{0',1'}(l')$ iff it satisfies the conditions

\item{(a)} $f(0) = 0'$

\item{(b)} $\forall a\from l\ (f(a) \sim_{0'} 1' \imp a \sim_0 1)$

\item{(c)} $\forall a,b,c,d\from l\ (\seg{f(a)}{f(b)} \shorter' \seg{f(c)}{f(d)}
\imp \seg ab \shorter \seg cd)$.

\indentedlayout{

\proof

Consider any such $\G,\G',l,l',0,1,0',1'$. (I shall drop the primes on $\out'$,
$\B'$, $\shorter'$.)

\ind Consider any oag homomorphism $f:\Cal P_{0,1}(l)\to\Cal P_{0',1'}(l')$.

\iind By theorem~0.11 $f(0) = 0'$.

\iind Consider any point $a\from l$ such that $f(a) \sim_{0'} 1'$.

\iiind By theorem~2.27(ix) $\T(0',1',0',f(a))$,

\iiind i.e., $0' < f(a)$,

\iiind so $0 < a$,

\iiind i.e., $\T(0,1,0,a)$

\iiind so by theorem~2.27(ix) $a \sim_0 1$.

\iind This shows that $\forall a\from l\ (f(a) \sim_{0'} 1' \imp
a \sim_0 1)$.

\iind Consider any points $a,b,c,d\from l$ such that
$\seg{f(a)}{f(b)} \shorter \seg{f(c)}{f(d)}$.

\iiind By theorem~4.4(i) $f(c) \apart f(d)$,

\iiind so $f(c) < f(d) \OR f(d) < f(c)$.

\iiind Also $c \apart d$,

\iiind so by theorem~4.4(v) $a \apart b \OR \seg ab \shorter \seg cd$,

\iiind i.e., $a < b \OR b < a \OR \seg ab \shorter \seg cd$.

\iiind Suppose $f(c) < f(d)$ and $a < b$.

\iiiind Then $0 < f(d)-f(c)$,

\iiiind so $0 < f(b)-f(a) \OR f(b)-f(a) < f(d)-f(c)$.

\iiiind Suppose $0 < f(b)-f(a)$.

\iiiiind Then $f(a) < f(b)$,

\iiiiind so by theorem~4.111(i) $f(b)-f(a) < f(d)-f(c)$.

\iiiind This shows that $0 < f(b)-f(a) \imp f(b)-f(a) < f(d)-f(c)$.

\iiiind Thus in either case $f(b)-f(a) < f(d)-f(c)$,

\iiiind so $f(c+b) = f(c)+f(b) < f(a)+f(d) = f(a+d)$,

\iiiind so $c+b < a+d$,

\iiiind so $b-a < d-c$;

\iiiind we also have $c < d$, so by theorem~4.111(i) $\seg ab \shorter \seg cd$.

\iiind This shows that $f(c) < f(d) \and a < b \imp \seg ab \shorter \seg cd$.

\iiind Similarly $f(c) < f(d) \and b < a \imp \seg ab \shorter \seg cd$
and $f(d) < f(c) \and a < b \imp \seg ab \shorter \seg cd$

\iiind and $f(d) < f(c) \and b < a \imp \seg ab \shorter \seg cd$.

\iiind Thus in all cases $\seg ab \shorter \seg cd$.

\iind This shows that
$\forall a,b,c,d\from l\ (\seg{f(a)}{f(b)} \shorter \seg{f(c)}{f(d)} \imp \seg
ab \shorter \seg cd)$.

\ind This shows that, for any oag homomorphism $f:\Cal P_{0,1}(l)\to\Cal
P_{0'1'}(l')$, conditions (a,b,c) hold.

\ind Conversely, consider any function $f:points(l)\to points(l')$ satisfying
conditions (a,b,c).

\iind Consider any points $a,b\from l$ such that $f(a) \apart f(b)$.

\iiind By theorem~4.4(iv) $\seg{f(a)}{f(a)} \shorter \seg{f(a)}{f(b)}$,

\iiind so by condition~(c) $\seg aa \shorter \seg ab$,

\iiind so by theorem~4.4(iv) $a \apart b$.

\iind This shows that $\forall a,b\from l\ (f(a) \apart f(b) \imp a \apart
b)$.~(1).

\iind Consider any point $a\from l$ such that $0' < f(a)$.

\iiind This means $\T(0',1',0',f(a))$,

\iiind so by theorem~2.27(ix) $f(a) \sim_{0'} 1'$,

\iiind so by condition~(b) $a \sim_0 1$,

\iiind so by theorem~2.27(ix) $\T(0,1,0,a)$,

\iiind i.e., $0 < a$.

\iind This shows that $\forall a\from l\ (0' < f(a) \imp 0 < a)$.~(2)

\iind Consider any point $a\from l$ such that $f(a) < 0'$.

\iiind Then $f(a) \apart 0'$,

\iiind so by (1) $a \apart 0$,

\iiind so $-a < 0 < a \OR a < 0 < -a$,

\iiind so by theorem~4.109(ii) $\B(-a,0,a)$,

\iiind so by theorem~4.3(ii) $\seg 0a \shorter \seg{(-a)}a$,

\iiind so by condition~(c) $\seg{0'}{f(a)} \shortereq \seg{f(-a)}{f(a)}$,

\iiind so, since $0' \apart f(a)$, theorem~4.4(v) gives $f(-a) \apart f(a)$.

\iiind By theorem~4.108(iv) $\seg{(-a)}{0} \cong \seg 0a$,

\iiind so by condition~(c) $\seg{(f(-a))}{0'} \cong \seg{0'}{f(a)}$.

\iiind Thus by theorem~4.3(i) $\B(f(-a),0',f(a))$,

\iiind so by theorem~4.109(ii) $0' < f(-a)$,

\iiind so by (2) $0 < -a$,

\iiind so $a < 0$,

\iiind This shows that $\forall a\from l\ (f(a) < 0' \imp a < 0)$.~(3)

\iind Consider any points $a,b\from l$ such that $f(a) < f(b)$.

\iiind Then $f(a) \apart f(b)$,

\iiind so by (1) $a \apart b$,

\iiind so $a < b \OR b < a$.

\iiind Suppose $b < a$.

\iiiind This means $\T(0,1,b,a)$,

\iiiind so choose points $e_1,e_2$ such that $\B_4(e_1,0,1,e_2)$ and
$\B_4(e_1,b,a,e_2)$.

\iiiind Then $e_1,e_2 \in ab = l$.

\iiiind Suppose $f(e_1) < f(b)$.

\iiiiind Since $f(a) < f(b)$, theorem~4.109(iii) gives
$f(e_1) \sim_{f(b)} f(a)$,

\iiiiind so by theorem~4.6(vii) $\seg{f(e_1)}{f(a)} \shorter
\seg{f(e_1)}{f(b)};\, \seg{f(b)}{f(a)}$,

\iiiiind so by condition~(c) $\seg{e_1}a \shorter \seg{e_1}b;\, \seg ba$,

\iiiiind so by theorem~4.6(vii) $e_1 \sim_b a$,

\iiiiind which contradicts $\B(e_1,b,a)$.

\iiiind This shows that $f(b) \le f(e_1)$.

\iiiind Similarly $f(e_2) \le f(a)$.

\iiiind Since $\B_4(e_1,0,1,e_2)$ theorem~4.109(ii) gives $e_1 < 0 < 1 < e_2$,

\iiiind so, by (2) and (3), $f(e_1) \le 0' \le f(e_2)$.

\iiiind Thus we have $0' \le f(e_2) \le f(a) < f(b) \le f(e_1) \le 0'$,

\iiiind which is a contradiction.

\iiind This refutes $b < a$.

\iiind Hence $a < b$.

\iind This shows that $\forall a,b\from l\ (f(a) < f(b) \imp a < b)$.~(4)

\iind Consider any points $a,b,c,d\from l$ such that $a < b$ and $c < d$
and $b-a = d-c$.

\iiind By theorem~4.111(i) $\seg ab \cong \seg cd$,

\iiind so by condition~(c) $\seg{f(a)}{f(b)} \cong \seg{f(c)}{f(d)}$.

\iiind By (4), $f(a) \le f(b)$ and $f(c) \le f(d)$.

\iiind So by theorem~4.111(i) $f(b)-f(a) = f(d)-f(c)$.

\iind This shows that $\forall a,b,c,d\from l\ (a < b \and c < d
\and b-a = d-c \imp f(b)-f(a) = f(d)-f(c))$.

\iind Hence by theorem~0.14 $f:\Cal P_{0,1}(l) \to \Cal P_{0',1'}(l')$ is an oag
homomorphism.

\ind This shows that any function $f:points(l)\to points(l')$ satisfying
conditions (a,b,c) is an oag homomorphism.

This proves the theorem. \qed }

\subhead{4.14. Cells and polygons}
Recall the concepts of half-plane, cell and polygon, defined in \S2.10. $\HP(P)$
is the set of halfplanes in $P$, $\cell(P)$ is the set of cells in $P$,
$\poly(P)$ is the set of polygons in $P$, and $\bpoly(P)$ is the set of bounded
polygons in $P$. We first extend the relation $T_{abc}^{a'b'c'}$ of \S4.8 to
half-planes, cells and polygons.

\defn If $a,b,c$ are contralinear points on a plane $P$, and $a',b',c'$ are
contralinear points on a plane $P'$, where $\triangle abc \cong
\triangle{a'}{b'}{c'}$, then

\blob given half-planes, $X\equiv (l,d)$ in $P$ and $Y\equiv (l',d')$ and $P'$,
define
$$ T_{abc}^{a'b'c'}(X,Y) \iff T_{abc}^{a'b'c'}(l,l') \and
T_{abc}^{a'b'c'}(d,d'); $$

\blob given cells $C \equiv (X_1,\ldots X_m)$ in $P$ and $C' \equiv (Y_1,\ldots
Y_n)$ in $P'$, define
$$ T_{abc}^{a'b'c'}(C,C') \iff m=n \and T_{abc}^{a'b'c'}(X_1,Y_1) \and
\cdots \and T_{abc}^{a'b'c'}(X_m,Y_m); $$

\blob given polygons $U \equiv (C_1,\ldots C_m)$ in $P$ and
$U' \equiv (C'_1,\ldots C'_n)$ in $P'$, define
$$ T_{abc}^{a'b'c'}(U,U') \iff m=n \and T_{abc}^{a'b'c'}(C_1,C'_1) \and
\cdots \and T_{abc}^{a'b'c'}(C_m,C'_m). $$

\medskip\f
Note that these relations do not respect equality.

\theorem 4.117. If $a,b,c$ are contralinear points on a plane $P$, and
$a',b',c'$ are contralinear points on a plane $P'$, such that $\triangle abc
\cong \triangle{a'}{b'}{c'}$, then (defining $T \equiv T_{abc}^{a'b'c'}$)

\item{(i)} $\forall X:\HP(P)\ \exists! X':\HP(P')\ T(X,X')$ and
$\forall X':\HP(P')\ \exists! X:\HP(P)\ T(X,X')$

\item{(ii)} $\forall C:\cell(P)\ \exists! C':\cell(P')\ T(C,C')$
and $\forall C':\cell(P')\ \exists! C:\cell(P)\ T(C,C')$

\item{(iii)} $\forall U:\poly(P)\ \exists! U':\poly(P')\ T(U,U')$
and $\forall U':\poly(P')\ \exists! U:\poly(P)\ T(U,U')$

\item{(iv)} $\forall X:\HP(P)\ \forall X':\HP(P')\ \forall d\from P\ \forall
d'\from P'\ (T(X,X') \and T(d,d') \imp (d \in \int_P X \iff {d' \in \int_{P'}
X'}))$

\item{(v)} $\forall X:\HP(P)\ \forall X':\HP(P')\ \forall d\from P\ \forall
d'\from P'\ (T(X,X') \and T(d,d') \imp (d \in \ext_P X \iff {d' \in \ext_{P'}
X'}))$

\item{(vi)} $\forall C:\cell(P)\ \forall C':\cell(P')\ \forall d\from P\
\forall d'\from P'\ (T(C,C') \and T(d,d') \imp
(d \in \int_P C \iff {d' \in \int_{P'} C'}))$

\item{(vii)} $\forall C:\cell(P)\ \forall C':\cell(P')\ \forall d\from P\
\forall d'\from P'\ (T(C,C') \and T(d,d') \imp
(d \in \ext_P C \iff {d' \in \ext_{P'} C'}))$

\item{(viii)} $\forall U:\poly(P)\ \forall U':\poly(P')\ \forall d\from P\
\forall d'\from P'\
(T(U,U') \and T(d,d') \imp (d \in \int_P U \iff {d' \in \int_{P'} U'}))$

\item{(ix)} $\forall U:\poly(P)\ \forall U':\poly(P')\ \forall d\from P\
\forall d'\from P'\
(T(U,U') \and T(d,d') \imp (d \in \ext_P U \iff {d' \in \ext_{P'} U'}))$

\item{(x)} $\forall C,D:\cell(P)\ \forall C',D':\cell(P')\
(T(C,C') \and T(D,D') \imp (C \subsetll D \iff C' \subsetll D'))$

\item{(xi)} $\forall U,V:\poly(P)\ \forall U',V':\poly(P')\
(T(U,U') \and T(V,V') \imp (U \subsetll V \iff U' \subsetll V'))$

\item{(xii)} $\forall^\text{cl} d,e,f\from P\ \forall^\text{cl} d',e',f'\from
P'\ (T(d,d') \and T(e,e') \and T(f,f') \iff T(\tricell
def,\tricell{d'}{e'}{f'}))$

\item{(xiii)} $\forall C,D:\cell(P)\ \forall C',D':\cell(P')\
(T(C,C') \and T(D,D') \and \disj(C,D) \imp \disj(C',D'))$

\item{(xiv)} $\forall U,V:\poly(P)\ \forall U',V':\poly(P')\
(T(U,U') \and T(V,V') \and \disj(U,V) \imp \disj(U',V'))$

\item{(xv)} $\forall U:\poly(P)\ \forall U':\poly(P')\ (T(U,U') \and \disc(U)
\imp \disc(U'))$

\item{(xvi)} $\forall U,V:\poly(P)\ \forall U',V':\poly(P')\
(T(U,U') \and T(V,V') \imp T(U \cup V,U' \cup V'))$

\item{(xvii)} $\forall U:\poly(P)\ \forall U':\poly(P')\ (T(U,U') \and
\bounded(U) \imp \bounded(U'))$

\item{(xviii)} $\forall U:\poly(P)\ \forall U':\poly(P')\ (T(U,U') \and
\inhab(U) \imp \inhab(U'))$

\indentedlayout{

\proof

Consider any planes $P,P'$, any contralinear points $a,b,c$ on $P$, and any
contralinear points $a',b',c'$ on $P'$.

\ind (i) The first statement follows from theorem~4.87(v) and theorem~4.88(ii).
The second statement follows by theorem~4.87(iii) and theorem~4.88(iii).

\ind (ii)

\ind Consider any cell $C\equiv(X_1,\ldots X_m)$ in $P$.

\iind By part~(i) choose half-planes $X'_1,\ldots X'_m$ in $P'$ such that
$T(X_1,X'_1), \ldots\allowbreak T(X_m,X'_m)$,

\iind and choose a cell $C'\equiv(X'_1,\ldots X'_m)$ in $P'$.

\iind Then $T(C,C')$.

\iind Thus $\exists C':\cell(P')\ T(C,C')$.

\iind To show uniqueness consider any cells $C'\equiv(X'_1,\ldots X'_{n'})$ and
$C'' \equiv (X''_1,\ldots X''_{n''})$ in $P'$ such that $T(C,C')$ and
$T(C,C'')$.

\iiind Then $m=n',n''$,

\iiind and, for each $i:\set{1,\ldots m}$,
$T(X_i,X'_i)$ and $T(X_i,X''_i)$, so by part~(i) $X'_i=X''_i$,

\iiind so by theorem~2.72(ii) $C' = C''$.

\iind This shows that $\exists^{\le1} C'\ T(C,C')$.

\iind Thus $\exists! C'\ T(C,C')$.

\ind This shows that
$\forall C:\cell(P)\ \exists! C':\cell(P')\ T(C,C')$.

\ind The second statement is equivalent, by theorem~4.87(iii).

\medbreak

\ind (iii)

\ind Consider any polygon $U\equiv(C_1,\ldots C_m)$ in $P$.

\iind By part~(ii) choose cells $C'_1,\ldots C'_m$ in $P$ such that
$T(C_1,C'_1), \ldots T(C_m,C'_m)$,

\iind and choose a cell $U'\equiv(C'_1,\ldots C'_m)$ in $P$.

\iind Then $T(U,U')$.

\iind Thus $\exists U':\cell(P')\ T(U,U')$.

\iind To show uniqueness consider any polygons $U'\equiv(C'_1,\ldots C'_{n'})$
and $U''\equiv(C''_1,\ldots C''_{n''})$ in $P'$ such that $T(U,U')$ and
$T(U,U'')$.

\iiind Then $m=n',n''$,

\iiind and, for each $i:\set{1,\ldots m}$,
$T(C_i,C'_i)$ and $T(C_i,C''_i)$, so by part~(ii) $C'_i=C''_i$,

\iiind so by theorem~2.85(ii) $U' = U''$.

\iind This shows that $\exists^{\le1} U':\poly(P)\ T(U,U')$.

\iind Thus $\exists! U':\poly(P)\ T(U,U')$.

\ind This shows that
$\forall U:\poly(P)\ \exists! U':\cell(P')\ T(U,U')$.

\ind The second statement is equivalent, by theorem~4.87(iii).

\medbreak

\ind (iv--ix) follow immediately from theorem~4.88(v,vi).

\medbreak

\ind (x)

\ind Consider any cells $C,D$ in $P$ and any cells $C',D'$ in $P'$ such that
$T(C,C')$ and $T(D,D')$.

\iind Suppose $C \subsetll D$.

\iiind Choose a point $d$ such that $d \in \ext_P C$ and $d \in \int_P D$.

\iiind By theorem~4.87(v) choose the point $d'$ such that
$T(d,d')$.

\iiind By parts~(vi,vii) $d' \in \ext_{P'} C'$ and $d' \in \int_{P'} D'$,

\iiind so $C' \subsetll D'$.

\iind This shows that $C \subsetll D \imp C' \subsetll D'$.

\iind The converse is similar.

\ind This shows that $\forall C,D:\cell(P)\ \forall C',D':\cell(P')\
(T(C,C') \and T(D,D') \imp (C \subsetll D \iff C' \subsetll D'))$.

\medbreak

\ind (xi) is proved similarly to (x).

\medbreak

\ind (xii)

\ind Consider any contralinear points $d,e,f\from P$ and contralinear points
$d',e',f'\from P'$.

\iind Suppose $T(d,d')$ and $T(e,e')$ and $T(f,f')$.

\iiind We have $d,e \in de$ and $d',e' \in d'e'$, so $T(de,d'e')$,

\iiind so $T((de,f),(d'e',f'))$,

\iiind and similarly $T((ef,d),(e'f',d'))$ and $T((fd,e),(f'd',e'))$.

\iiind Thus $T(\tricell def,\tricell{d'}{e'}{f'})$.

\iind This shows that $T(d,d') \and T(e,e') \and T(f,f') \imp T(\tricell
def,\tricell{d'}{e'}{f'})$.

\iind Suppose $T(\tricell def,\tricell{d'}{e'}{f'})$.

\iiind Then $T((de,f),(d'e',f'))$ and $T((ef,d),(e'f',d'))$ and
$T((fd,e),(f'd',e'))$,

\iiind so $T(f,f')$ and $T(d,d')$ and $T(e,e')$, respectively.

\iind This shows that $T(\tricell def,\tricell{d'}{e'}{f'}) \imp
T(d,d') \and T(e,e') \and T(f,f')$.

\ind This shows that $\forall^\text{cl} d,e,f\from P\ \forall^\text{cl}
d',e',f'\from P'\ (T(d,d') \and T(e,e') \and T(f,f') \iff T(\tricell
def,\tricell{d'}{e'}{f'}))$.

\medbreak

\ind (xiii)

\ind Consider any cells $C,D$ in $P$ and $C',D'$ in $P'$ such that
$T(C,C')$ and $T(D,D')$ and $\disj(C,D)$.

\iind Consider any point $d'$ such that $d' \in \int_{P'} C'$ and $d' \in
\int_{P'} D'$.

\iiind Then $d' \in P'$,

\iiind so by theorem~4.87(iii,v) choose the point $d\from P$ such that
$T(d,d')$.

\iiind By part~(vi) $d \in \int_P C$ and $d \in \int_P D$,

\iiind which is impossible since $\disj(C,D)$.

\iind This shows that $\NOT\, \exists d'\ (d' \in \int_{P'} C' \and d' \in
\int_{P'} D')$,

\iind i.e., $\disj(C',D')$.

\ind This shows that $\forall C,D:\cell(P)\ \forall C',D':\cell(P')\ (T(C,C')
\and T(D,D') \and \disj(C,D) \imp \disj(C',D'))$.

\medbreak

\ind (xiv) is proved just like part~(xiii).

\medbreak

\ind (xv) follows immediately from part~(xiii).

\medbreak

\ind (xvi)

\ind Consider any polygons $U \equiv (C_1,\ldots C_m)$ and $V \equiv
(D_1,\ldots D_n)$ in $P$ and any polygons $U \equiv (C'_1,\ldots C'_{m'})$ and
$V' \equiv (D'_1,\ldots D'_{n'})$ in $P'$ such that $T(U,U')$ and $T(V,V')$.

\iind Then $m=m'$ and $\bigwedge_{i=1}^m T(C_i,C'_i)$ and $n=n'$ and
$\bigwedge_{j=1}^n T(D_j,D'_j)$,

\iind so $T((C_1,\ldots C_m,D_1,\ldots D_n), (C'_1,\ldots C'_m,D'_1,\ldots
D'_n))$,

\iind i.e., $T(U \cup V, U' \cup V')$.

\ind This shows that $\forall U,V:\poly(P)\ \forall U',V':\poly(P')\
(T(U,U') \and T(V,V') \imp T(U \cup V,U' \cup V'))$.

\medbreak

\ind (xvii)

\ind Consider any bounded polygon $U$ in $P$ and any polygon $U'$ in $P$ such
that $T(U,U')$.

\iind Choose contralinear points $d_1,e_1,f_1$, \dots, contralinear points
$d_n,e_n,f_n$ in $P$ such that $U \subseteq (\tricell{d_1}{e_1}{f_1}, \ldots
\tricell{d_n}{e_n}{f_n})$.

\iind Choose the points $d'_1,e'_1,f'_1,\ldots d'_n,e'_n,f'_n$ in $P'$ such
that $T(d_1,d'_1),\allowbreak T(e_1,e'_1),\allowbreak T(f_1,f'_1),\allowbreak
\ldots T(d_n,d'_n), T(e_n,e'_n), T(f_n,f'_n)$.

\iind By part~(xii) $T(\tricell{d_1}{e_1}{f_1}, \tricell{d'_1}{e'_1}{f'_1})$,
\dots\ $T(\tricell{d_n}{e_n}{f_n}, \tricell{d'_n}{e'_n}{f'_n})$,

\iind so $T((\tricell{d_1}{e_1}{f_1}, \ldots
\tricell{d_n}{e_n}{f_n}), (\tricell{d'_1}{e'_1}{f'_1}, \ldots
\tricell{d'_n}{e'_n}{f'_n}))$,

\iind so by part~(xi) $U' \subseteq (\tricell{d'_1}{e'_1}{f'_1}, \ldots
\tricell{d'_n}{e'_n}{f'_n})$,

\iind so $U'$ is bounded.

\ind This shows that $\forall U:\poly(P)\ \forall U':\poly(P')\ (T(U,U') \and
\bounded(U) \imp \bounded(U'))$.

\medbreak

\ind (xviii)

\ind Consider any inhabited polygon $U$ in $P$ and any polygon $U'$ in $P$ such
that $T(U,U')$.

\iind Choose a point $d \from \int_P U$.

\iind Then $d \in P$,

\iind so by theorem~4.87(v) choose the point $d'\from P'$ such that
$T(d,d')$.

\iind By part~(viii) $d' \in \int_{P'} U'$,

\iind so $U'$ is inhabited.

\ind This shows that $\forall U:\poly(P)\ \forall U':\poly(P')\ (T(U,U') \and
\inhab(U) \imp \inhab(U'))$.

This proves the theorem. \qed }

\theorem 4.118.

\item{(i)} $\forall P\ \forall a_1,\ldots a_n\from P\ \exists X:\HP(P)\
a_1,\ldots a_n \in \int_P X$

\item{(ii)} $\forall P\ \forall U\from\bpoly(P)\
\exists X:\HP(P)\ U \subseteq ((X))$

\item{(iii)} $\forall P,P'\ \forall U:\bpoly(P)\
\forall X':\HP(P')\ {\exists^\text{cl}a,b,c\from P}\
{\exists^\text{cl}a',b',c'\from P'}\ \newline ({\triangle abc \cong
\triangle{a'}{b'}{c'}} \and \exists U':\bpoly(P')\ (T_{abc}^{a'b'c'}(U,U') \and
U' \subseteq ((X'))))$

\item{(iv)} $\forall P,P'\ \forall U:\bpoly(P)\ \forall V':\bpoly(P')\
{\exists^\text{cl}a,b,c\from P}\ {\exists^\text{cl}a',b',c'\from P'}\
({\triangle abc \cong \triangle{a'}{b'}{c'}} \and \newline \exists
U':\bpoly(P')\ (T_{abc}^{a'b'c'}(U,U') \and \disj(U',V')))$

\indentedlayout{

\proof

(i)

Consider any plane $P$ and points $a_1,\ldots a_n\from P$.

\ind By theorem~1.10(iv) choose a line $l \liesin P$.

\ind Define points $b_1 \equiv \pi_l(a_1)$, \dots\ $b_n \equiv \pi_l(a_n)$.

\ind Then $b_1,\ldots b_n \in l \liesin P$.

\ind By theorem~2.11 choose points $c,d\from l$ such that $\forall
i:\set{1,\ldots n}\ \B(c,b_i,d)$.

\ind By theorem~4.50(ii) choose the plane $Q$ such that $Q \perp_c l$.

\ind Then $P \perp Q$,

\ind so by theorem~4.57(ii) choose a line $m$ such that $P \perp_m Q$.

\ind Then $c \in l \liesin P$ and $c \in Q$, so $c \in m$.

\ind Since $Q \perp_c l$ and $c \in m \liesin Q$, theorem~4.49(iv) gives $m
\perp_c l$.

\ind Consider any $i:\set{1,\ldots n}$.

\iind We have $b_i \apart c$, i.e., $\pi_l(a_i) \apart \pi_l(c)$,

\iind so since $c \in Q$ and $Q \perp l$ theorem~4.70(iii) gives $a_i \out Q$,

\iind which since $m \liesin Q$ implies $a_i \out m$,

\iind so
$$\eqqalign\quad{
a_i &\sim_{mP} b_i &\text{by theorem~4.72(ii)} \cr
&\sim_{mP} d
&\text{by theorem~2.23(vi), since $m \apart l$ and $b_i \sim_c d$ and
$c,b_i,d \in l$,} \cr
}$$

\iind so $d \out m$ and $a_i \in \int_P\, (m,d)$.

\ind This shows that $a_1,\ldots a_n \in \int_P\, (m,d)$,

\ind so $\exists X:\HP(P)\ a_1,\ldots a_n \in \int_P X$.

This shows that $\forall P\ \forall a_1,\ldots a_n\from P\ \exists X:\HP(P)\
a_1,\ldots a_n \in \int_P X$.

\medbreak

(ii)

Consider any plane $P$ and bounded polygon $U$ in $P$.

\ind Choose contralinear points $a_1,b_1,c_1$, \dots, contralinear points
$a_n,b_n,c_n$ in $P$ such that $U \subseteq (\tricell{a_1}{b_1}{c_1},\ldots
\tricell{a_n}{b_n}{c_n})$.

\ind By part~(i) choose a halfplane $X$ in $P$ such that
$a_1,b_1,c_1,\ldots a_n,b_n,c_n \in \int_P X$.

\ind Consider any $i:\set{1,\ldots n}$.

\iind By theorem~2.79(viii) $\tricell{a_i}{b_i}{c_i} \subseteq (X)$,

\iind or, in terms of polygons, by theorem~2.85(xiii)
$(\tricell{a_i}{b_i}{c_i}) \subseteq ((X))$.

\ind This shows that $\forall i:\set{1,\ldots n}\
(\tricell{a_i}{b_i}{c_i}) \subseteq ((X))$.

\ind Hence by theorem~2.87(iv) $U \subseteq (\tricell{a_1}{b_1}{c_1},\ldots
\tricell{a_n}{b_n}{c_n}) \subseteq ((X))$.

\ind Thus $\exists X:\HP(P)\ U \subseteq (\tricell{a_1}{b_1}{c_1},\ldots
\tricell{a_n}{b_n}{c_n}) \subseteq ((X))$.

This shows that $\forall P\ \forall U:\bpoly(P)\ \exists X:\HP(P)\ U \subseteq
((X))$.

\medbreak

(iii)

Consider any planes $P,P'$, any bounded polygon $U$ in $P$, and any halfplane
$X'\equiv(l',d')$ in $P'$.

\ind By part~(ii) choose a halfplane $Y\equiv(l,a)$ in $P$ such that $U
\subseteq ((Y))$.

\ind Choose separate points $b,c \from l$.

\ind Then $a \out l = bc$, i.e., $a,b,c$ are contralinear.

\ind Choose separate points $b',c^* \in l'$.

\ind By theorem~4.3(iv) choose the point $c'$ such that $c' \sim_{b'} c^*$ and
$\C bc$.

\ind Then $b' \apart c'$ and $c' \in l'$ and $d' \out l' = b'c'$, i.e.,
$d',b',c'$ are contralinear.

\ind By theorem~4.15(iv) choose the point $a'$ such that $a' \sim_{l'P'} d'$
and $\C ab$ and $\C ac$.

\ind Then $\triangle abc \cong \triangle{a'}{b'}{c'}$.

\ind Now $T_{abc}^{a'b'c'}(l,l')$ and $T_{abc}^{a'b'c'}(Y,Y')$, where $Y'
\equiv (l',a') = X'$,

\ind so $T_{abc}^{a'b'c'}(((Y)),((Y')))$, and, using theorem~2.85(xiii),
$((Y')) = ((X'))$.

\ind By theorem~4.117(iii) choose the polygon $U'$ such that
$T_{abc}^{a'b'c'}(U,U')$.

\ind By theorem~4.117(xvii) $U'$ is bounded.

\ind By theorem~4.117(xi) $U' \subseteq ((Y')) = ((X'))$.

\ind Thus $\exists U':\bpoly(P')\ U' \subseteq ((X'))$.

\ind Thus ${\exists^\text{cl}a,b,c\from P}\
{\exists^\text{cl}a',b',c'\from P'}\ ({\triangle abc \cong
\triangle{a'}{b'}{c'}} \and \newline \exists U':\poly(P')\
(T_{abc}^{a'b'c'}(U,U') \and {U' \subseteq ((X'))}))$.

This shows that $\forall P,P'\ \forall U:\bpoly(P)\ \forall X':\HP(P')\
{\exists^\text{cl}a,b,c\from P}\ {\exists^\text{cl}a',b',c'\from P'}\ \newline
({\triangle abc \cong \triangle{a'}{b'}{c'}} \and \exists U':\bpoly(P')\
(T_{abc}^{a'b'c'}(U,U') \and {U' \subseteq ((X'))}))$.

\medbreak

(iv)

Consider any planes $P,P'$ and any bounded polygons $U$ in $P$ and $V'$ in $P'$.

\ind By part~(ii) choose a halfplane $X'$ in $P'$ such that $V' \subseteq
((X'))$.

\ind By part~(iii) choose contralinear $a,b,c$ in $P$ and contralinear
$a',b',c'$ in $P'$ such that $\triangle abc \cong \triangle{a'}{b'}{c'}$ and a
bounded polygon $U'$ in $P'$ such that $T_{abc}^{a'b'c'}(U,U')$ and $U'
\subseteq ((\compl{X'}))$.

\ind By theorem~2.91(x) $\disj(\compl{((X'))}, ((X')))$,

\ind and $\compl{((X'))} \equiv ((\compl{X'}))$,

\ind so $\disj(((\compl{X'})), ((X')))$,

\ind so by theorem~2.88(ii) $\disj(U',V')$.

\ind Thus ${\exists^\text{cl}a,b,c\from P}\
{\exists^\text{cl}a',b',c'\from P'}\ ({\triangle abc \cong
\triangle{a'}{b'}{c'}} \and \exists U':\poly(P')\ (T_{abc}^{a'b'c'}(U,U')
\newline \and \disj(U',V')))$.

This shows that $\forall P,P'\ \forall U:\bpoly(P)\ \forall V':\bpoly(P')\
{\exists^\text{cl}a,b,c\from P}\ {\exists^\text{cl}a',b',c'\from P'}\ \newline
({\triangle abc \cong \triangle{a'}{b'}{c'}} \and \exists U':\bpoly(P')\
(T_{abc}^{a'b'c'}(U,U') \and \disj(U',V')))$. \qed }

\theorem 4.119. For any contralinear points $a,b,c$ on a plane $P$, and
contralinear points $a',b',c'$ on a plane $P'$, such that $\triangle abc \cong
\triangle{a'}{b'}{c'}$, (defining $T \equiv T_{abc}^{a'b'c'}$)

\item{} for any quadrilateral cell $\quadcell defg$ in $P$, and points
$d',e',f',g'\from P'$ such that $T(d,d')$ and $T(e,e')$ and $T(f,f')$ and
$T(g,g')$ then $\quadcell{d'}{e'}{f'}{g'}$ is a quadrilateral cell in $P'$ and
$T(\quadcell defg, \quadcell{d'}{e'}{f'}{g'})$.

\indentedlayout{

\proof

Consider any planes $P,P'$ and any such points $a,b,c,a',b',c'$.

\ind Consider any quadrilateral cell $\quadcell defg$ in $P$, and points
$d',e',f',g'\from P'$ such that $T(d,d')$ and $T(e,e')$ and $T(f,f')$ and
$T(g,g')$.

\iind Then $\apart\!(d,e,f,g)$ and $d \simapart_{eg,P} f$ and $e
\simapart_{df,P} g$,

\iind so by theorem~4.87(vii) $\apart\!(d',e',f',g')$,

\iind and $T(eg,e'g')$ and $T(df,d'f')$,

\iind so by theorem~4.88(v) $d' \simapart_{e'g',P'} f'$ and $e'
\simapart_{d'f',P'} g'$,

\iind so $\quadcell{d'}{e'}{f'}{g'}$ is a quadrilateral cell in $P'$.

\iind Also $T(de,d'e')$ and $f \out de$, so $f' \out d'e'$, so
$T((de,f),(d'e',f'))$,

\iind and similarly $T((ef,g),(e'f',g'))$ and $T((fg,d),(f'g',d'))$ and
$T((gd,e),(g'd',e'))$,

\iind so $T(\quadcell defg, \quadcell{d'}{e'}{f'}{g'})$.

\ind This proves the statement about any $\quadcell defg$ and points
$d',e',f',g'$.

This proves the theorem. \qed }

\defn Congruence relations $\cong$ between cells and between polygons are
defined, for any planes $P,P'$, by
$$\eqalign{
&\forall C:\cell(P)\ \forall C':\cell(P')\
(C \cong C' \iff \exists^\text{cl} a,b,c\from P\ \exists^\text{cl}
a',b',c'\from P'\
\cr&\hskip200pt
(\triangle abc \cong \triangle{a'}{b'}{c'}
\and T_{abc}^{a'b'c'}(C,C'))), \cr
&\forall U\equiv(C_1,\ldots C_m):\poly(P)\
\forall U'\equiv(C'_1,\ldots C'_n):\poly(P')\
\cr&\hskip200pt
\Bigl( U \cong U' \iff m=n \and \tbigwedge_{i=1}^m C_i \cong C'_i \Bigr).
}$$
(Note that, in the definition of $U \cong U'$, the constituent cells $C_1,\ldots
C_m$ may map to $C'_1,\ldots C'_m$ by \i{different} isometries, so $U'$ may be a
different shape from $U$.)

\theorem 4.120.

\item{(i)} $\forall P\ \forall C:\cell(P)\ C \cong C$

\item{(ii)} $\forall P,P'\ \forall C:\cell(P)\ \forall C':\cell(P')\ (C \cong
C' \imp C' \cong C)$

\item{(iii)} $\forall P,P',P''\ \forall C:\cell(P)\ \forall C':\cell(P')\
\forall C'':\cell(P'')\ (C \cong C' \and C' \cong C'' \imp C \cong C'')$

\item{(iv)} $\forall P\ \forall U:\poly(P)\ U \cong U$

\item{(v)} $\forall P,P'\ \forall U:\poly(P)\ \forall U':\poly(P')\ (U \cong
U' \imp U' \cong U)$

\item{(vi)} $\forall P,P',P''\ \forall U:\poly(P)\ \forall U':\poly(P')\
\forall U'':\poly(P'')\ (U \cong U' \and U' \cong U'' \imp U \cong U'')$

\item{(vii)} $\forall P,P'\ \forall U,V:\poly(P)\ \forall U',V':\poly(P')\
(U \cong U' \and V \cong V' \imp U \cup V \cong U' \cup V')$

\proof These follow immediately from the definitions, using theorem~4.87 and
theorem~4.117. \qed

\bigbreak\f
Recall the concepts of a triangle (a closed polyline) $\triangle abc$, defined
in \S2.7, and a triangular cell (a region in a plane) $\tricell abc$, defined in
\S2.10. $\triangle abc$ and $\tricell abc$ have the same interior points and the
same exterior points.

\theorem 4.121.

\item{(i)} $\forall P\ \forall^\text{cl} a,b,c\from P\ \forall d \from \int_P
\triangle abc\ \seg ad \shorter \seg ab; \seg ac$

\item{(ii)} $\forall P\ \forall^\text{cl} a,b,c\from P\ \forall d,e \from
\int_P \triangle abc\ \seg de \shorter \seg ab; \seg bc; \seg ca$

\item{(iii)} $\forall P\ \forall^\text{cl} a,b,c\from P\ \forall^\text{cl}
d,e,f\ \NOT(d,e,f \in \int_P \triangle abc \and \triangle def \cong \triangle
abc)$

\item{(iv)} $\forall P\ \forall^\text{cl} a,b,c\from P\
\forall^\text{cl} d,e,f\from P\ (\triangle abc \cong \triangle def
\iff \tricell abc \cong \tricell def)$

\indentedlayout{

\proof

(i)

Consider any plane $P$, any contralinear points $a,b,c\from P$, and any point $d
\from \int_P \triangle abc$.

\ind By theorem 2.59(ix) choose a point $e$ such that $\B(a,d,e)$ and
$\B(b,e,c)$.

\ind By theorem~4.3(ii) and theorem~4.76(vi), $\seg ad \shorter \seg ae \shorter
\seg ab; \seg ac$.

This shows that $\forall P\ \forall^\text{cl} a,b,c\from P\ \forall d \from
\int_P \triangle abc\ \seg ad \shorter \seg ab; \seg ac$.

\medbreak

(ii)

Consider any plane $P$, any contralinear points $a,b,c\from P$, and any points
$d,e \from \int_P \triangle abc$.

\ind Then $d,e \in P$.

\ind Since $a \apart b$ theorem~4.4(v) gives $d \apart e \OR \seg de \shorter
\seg ab$.

\ind Suppose $d \apart e$.

\iind By theorem~2.59(xi) choose a point $f \from de$ such that $\B(a,f,b)
\OR \B(b,f,c) \OR \B(c,f,a)$.

\iind Suppose $\B(a,f,b)$.

\iiind Since $d,e \out ab$ and $f \in ab$ we have $\apart\!(d,e,f)$,

\iiind so by axiom~2.6 $\B(d,f,e) \OR \B(f,d,e) \OR \B(f,e,d)$.

\iiind Suppose $\B(d,f,e)$.

\iiiind Then $d \simapart_{ab,P} e$,

\iiiind which contradicts the fact that $d,e \in \int_P \triangle abc$, i.e.,
$d,e \sim_{ab,P} c$.

\iiind This rules out $\B(d,f,e)$.

\iiind Suppose $\B(f,d,e)$.

\iiiind By theorem~4.3(ii) and theorem~4.76(vi), $\seg de \shorter \seg fe
\shorter \seg ae; \seg be$.

\iiiind By part~(i) $\seg ae \shorter \seg ab; \seg ac$ and $\seg be \shorter
\seg ba; \seg bc$.

\iiiind Thus $\seg de \shorter \seg ab; \seg bc; \seg ca$.

\iiind This shows that $\B(f,d,e) \imp
\seg de \shorter \seg ab; \seg bc; \seg ca$.

\iiind Similarly $\B(f,e,d) \imp \seg de \shorter \seg ab; \seg bc; \seg ca$.

\iiind Thus in both cases $\seg de \shorter \seg ab; \seg bc; \seg ca$.

\iind This shows that $\B(a,f,b) \imp \seg de \shorter \seg ab; \seg bc; \seg
ca$.

\iind Similarly $\B(b,f,c) \imp \seg de \shorter \seg ab; \seg bc; \seg ca$
and $\B(c,f,a) \imp \seg de \shorter \seg ab; \seg bc; \seg ca$.

\iind Thus in all three cases $\seg de \shorter \seg ab; \seg bc; \seg ca$.

\ind This shows that $d \apart e \imp \seg de \shorter \seg ab; \seg bc; \seg
ca$.

\ind Thus in both cases $\seg de \shorter \seg ab; \seg bc; \seg ca$.

This shows that $\forall P\ \forall^\# a,b,c\from P\ \forall d,e \from \int_P
\triangle abc\ \seg de \shorter \seg ab; \seg bc; \seg ca$.

\medbreak

(iii)

Consider any plane $P$, any contralinear points $a,b,c\from P$, and any
contralinear points $d,e,f$ such that $d,e,f \in \int_P \triangle abc$ and
$\triangle def \cong \triangle abc$.

\ind Then $\seg de \cong \seg ab$ and $\seg ef \cong \seg bc$ and $\seg fd
\cong \seg ca$.

\ind By part~(ii) $\seg ab \cong \seg de \shorter \seg ab; \seg bc; \seg ca$,

\ind but $\seg ab \shorter \seg ab$ is impossible, so
$\seg ab \shorter \seg bc; \seg ca$.

\ind Suppose $\seg ab \shorter \seg bc$.

\iind By part~(ii) again $\seg ab \shorter \seg bc \cong \seg ef \shorter
\seg ab; \seg bc; \seg ca$,

\iind but $\seg ab \shorter \seg ab$ and $\seg bc \shorter \seg bc$ are
impossible, so in fact $\seg ab \shorter \seg bc \shorter \seg ca$.

\iind Applying part~(ii) again, $\seg ca \cong \seg fd \shorter
\seg ab; \seg bc; \seg ca$,

\iind but all three cases are impossible.

\ind This refutes $\seg ab \shorter \seg bc$.

\ind Similarly we refute $\seg ab \shorter \seg ca$.

\ind This gives a contradiction.

This shows that $\forall P\ \forall^\text{cl} a,b,c\from P\ \forall^\text{cl}
d,e,f\ \NOT(d,e,f \in \int_P \triangle abc \and \triangle def \cong \triangle
abc)$.

\medbreak

(iv)

Consider any plane $P$, any contralinear points $a,b,c\from P$, and any
contralinear points $d,e,f\from P$.

\ind Suppose $\triangle abc \cong \triangle def$.

\iind By theorem~4.87(i) $T_{abc}^{def}(a,d)$ and $T_{abc}^{def}(b,e)$ and
$T_{abc}^{def}(c,f)$,

\iind so by theorem~4.117(xii) $T_{abc}^{def}(\tricell abc, \tricell def)$,

\iind so $\tricell abc \cong \tricell def$.

\ind This shows that $\triangle abc \cong \triangle def
\imp \tricell abc \cong \tricell def$.

\ind Conversely suppose $\tricell abc \cong \tricell def$.

\iind Choose contralinear points $e,f,g$ and contralinear points $e',f',g'$
such that $\triangle efg \cong \triangle{e'}{f'}{g'}$ and (defining $T \equiv
T_{efg}^{e'f'g'}$) $T(\tricell abc,\tricell def)$.

\iind By theorem~4.117(xii) $T(a,d)$ and $T(b,e)$ and $T(c,f)$,

\iind so by theorem~4.87(vi) $\seg ab \cong \seg de$ and $\seg bc \cong \seg
ef$ and $\seg ca \cong \seg fd$,

\iind which means $\triangle abc \cong \triangle def$.

\ind This shows that $\tricell abc \cong \tricell def \imp \triangle abc \cong
\triangle def$.

This shows that $\forall P\ \forall^\text{cl} a,b,c\from P\ \forall^\text{cl}
d,e,f\from P\ (\triangle abc \cong \triangle def \iff \tricell abc \cong
\tricell def)$. \qed }

\bigbreak\f
Recall the concept of a \i{pointed} cell, defined in \S2.10 before theorem~2.81.

\theorem 4.122. For any pointed cell $C$ in a plane $P$, with vertices
$b_0,\ldots b_{n-1}$,
$$ \forall i:\Z_n\ \forall a\from\int_P C\ \exists j:\Z_n\sm\set i\
\seg{b_i}a \shorter \seg{b_i}{b_j}. $$

\indentedlayout{

\proof

Consider any pointed cell $C$ in a plane $P$, with vertices $b_0,\ldots
b_{n-1}$.

\ind If $n=3$, theorem~4.121(i) is the desired result.

\ind Suppose $n > 3$.

\iind Consider any $i:\Z_n$ and any point $a \from \int_P C$.

\iiind Then $a \sim_{b_ib_{i+1}} b_{i+2}$, so $a \out b_ib_{i+1}$, so
$a \apart b_i$.

\iiind Consider any $j:\closeopen{i+1,i-1}$.

\iiiind This means $i \ne j,j+1$, so $b_i,b_j,b_{j+1}$ are contralinear,

\iiiind so $b_ib_j \meets_{b_i} b_ib_{j+1}$,

\iiiind so $a \out b_ib_j; b_ib_{j+1}$,

\iiiind so $a \sim_{b_ib_j,P} b_{j+1} \OR a \simapart_{b_ib_j,P} b_{j+1} \OR
a \sim_{b_ib_{j+1},P} b_j \OR a \simapart_{b_ib_{j+1},P} b_j$.

\iiiind Suppose $a \simapart_{b_ib_j,P} b_{j+1}$.

\iiiiind Note that $a \sim_{b_ib_{i+1},P} b_{i+2}$,

\iiiiind so we cannot have $j = i+1$,

\iiiiind and hence $a \sim_{b_ib_{i+1},P} b_{i+2} \sim_{b_ib_{i+1},P} b_j,
b_{j+1}$,

\iiiiind so by theorem~2.24(iv) $a \sim_{b_ib_{j+1},P} b_j$.

\iiiind This shows that $a \simapart_{b_ib_j,P} b_{j+1} \imp a
\sim_{b_ib_{j+1},P} b_j$.

\iiiind Suppose $a \simapart_{b_ib_{j+1},P} b_j$.

\iiiiind If $j = i+1$ then $a \sim_{b_ib_j,P} b_{j+1}$.

\iiiiind Suppose $j \ne i+1$.

\iiiiiind Again, $a \sim_{b_ib_{i+1},P} b_{i+2} \sim_{b_ib_{i+1},P}
b_j,b_{j+1}$,

\iiiiiind so by theorem~2.24(iv) $a \sim_{b_ib_j,P} b_{j+1}$.

\iiiiind This shows that $j \ne i+1 \imp a \sim_{b_ib_j,P} b_{j+1}$.

\iiiiind Thus in either case $a \sim_{b_ib_j,P} b_{j+1}$.

\iiiind This shows that $a \simapart_{b_ib_{j+1},P} b_j \imp a \sim_{b_ib_j,P}
b_{j+1}$.

\iiiind Thus we can simplify the disjunction to $a \sim_{b_ib_j,P} b_{j+1} \OR
a \sim_{b_ib_{j+1},P} b_j$.

\iiind This shows that $\forall j:\closeopen{i+1,i-1}\ (a \sim_{b_ib_j,P}
b_{j+1} \OR a \sim_{b_ib_{j+1},P} b_j)$.

\iiind If we abbreviate $a \sim_{b_ib_j,P} b_{j+1}$ to $U_j$, and
$a \sim_{b_ib_{j+1},P} b_j$ to $D_j$,

\iiind then we have $U_{i+1}$ and $\forall j:\closeopen{i+1,i-1}\ (U_j \OR
D_j)$ and $D_{i-2}$.

\iiind Hence by a simple induction $\exists j:\closeopen{i+2,i-1}\ (U_{j-1} \and
D_j)$.

\iiind Choose such a $j$: hence $i \ne j-1,j,j+1$ and $a \sim_{b_ib_{j-1},P}
b_j$ and $a \sim_{b_ib_{j+1},P} b_j$.

\iiind Since $a \in \int_P C$ we also have $a \sim_{b_{j-1}b_j,P} b_{j+1}
\sim_{b_{j-1}b_j,P} b_i$ and $a \sim_{b_jb_{j+1},P} b_{j+2}
\sim_{b_jb_{j+1},P} b_i$.

\iiind By the closest-point hypothesis (lsCPH) choose a point $a^* \in b_ib_j$
such that $a \apart a^* \imp a \out b_ib_j$.

\iiind Hence $a^* \in b_ib_j \liesin P$.

\iiind By theorem~2.72(iv) $a \apart a^* \OR a^* \in \int_P C$.

\iiind Suppose $a \apart a^*$.

\iiiind Then $a \out b_ib_j$,

\iiiind so, since $b_{j-1} \simapart_{b_ib_j,P} b_{j+1}$, this gives $a
\sim_{b_ib_j,P} b_{j-1} \OR a \sim_{b_ib_j,P} b_{j+1}$,

\iiiind so $a \in \int_P \tricell b_ib_{j-1}b_j \OR a \in \int_P \tricell
b_ib_jb_{j+1}$,

\iiiind so by theorem~4.121(i) $\seg{b_i}a \shorter \seg{b_i}{b_{j-1}};
\seg{b_i}{b_j}; \seg{b_i}{b_{j+1}}$,

\iiiind so $\exists j:\Z_n\sm\set i\ \seg{b_i}a \shorter \seg{b_i}{b_j}$.

\iiind This shows that $a \apart a^* \imp \exists j:\Z_n\sm\set i\ \seg{b_i}a
\shorter \seg{b_i}{b_j}$.

\iiind Suppose $a^* \in \int_P C$.

\iiiind Then $a^* \sim_{b_ib_{i+1},P} b_{i+2}$ and $a^* \sim_{b_jb_{j+1},P}
b_{j+2}$,

\iiiind so $a^* \out b_ib_{i+1},b_{b_jb_{j+1}}$,

\iiiind so $a^* \apart b_i,b_j$,

\iiiind but also $b_i \apart b_j$,

\iiiind so by axiom~2.6 $\B(a^*,b_i,b_j) \OR \B(b_i,a^*,b_j) \OR
\B(b_i,b_j,a^*)$.

\iiiind Suppose $\B(a^*,b_i,b_j)$.

\iiiiind Then by theorem~2.17(viii) $a^* \simapart_{b_ib_{i+1},P} b_j
\sim_{b_ib_{i+1},P} b_{i+2}$,

\iiiiind so $a^* \in \ext_P C$,

\iiiiind contrary to hypothesis.

\iiiind This refutes $\B(a^*,b_i,b_j)$.

\iiiind Similarly we refute $\B(b_i,b_j,a^*)$.

\iiiind Thus in fact $\B(b_i,a^*,b_j)$,

\iiiind so by theorem~4.3(ii) $\seg{b_i}{a^*} \shorter \seg{b_i}{b_j}$,

\iiiind so by theorem~4.2(iii) $a^* \apart a \OR \seg{b_i}a \shorter
\seg{b_i}{b_j}$.

\iiiind Both cases give $\exists j:\Z_n\sm\set i\ \seg{b_i}a \shorter
\seg{b_i}{b_j}$.

\iiind This shows that $a^* \in \int_P C \imp \exists j:\Z_n\sm\set i\
\seg{b_i}a \shorter \seg{b_i}{b_j}$.

\iiind Hence in both cases $\exists j:\Z_n\sm\set i\ \seg{b_i}a \shorter
\seg{b_i}{b_j}$.

\iind This shows that $\forall i:\Z_n\ \forall a\from\int_P C\ \exists
j:\Z_n\sm\set i\ \seg{b_i}a \shorter \seg{b_i}{b_j}$.

\ind This shows that $n > 3 \imp \forall i:\Z_n\ \forall a\from\int_P C\ \exists
j:\Z_n\sm\set i\ \seg{b_i}a \shorter \seg{b_i}{b_j}$.

\ind Hence in both cases $\forall i:\Z_n\ \forall a\from\int_P C\ \exists
j:\Z_n\sm\set i\ \seg{b_i}a \shorter \seg{b_i}{b_j}$.

This proves the theorem. \qed }

\theorem 4.123. For any pointed cell $C$ in a plane $P$, with vertices
$b_0,\ldots b_{n-1}$,
$$ \forall c,d \from \int_P C\ \exists i,j:\Z_n\ \seg cd \shorter
\seg{b_i}{b_j}. $$

\indentedlayout{

\proof

Consider any pointed cell $C$ in a plane $P$, with vertices $b_0,\ldots
b_{n-1}$.

\ind Consider any points $c,d\from\int_P C$.

\iind Consider any $i:\Z_n$.

\iiind By theorem~2.82(v) $d \apart b_i$,

\iiind so by the closest-point hypothesis (lsCPH) choose a point $c^* \from
b_id$ such that $c \apart c^* \imp c \out b_id$.

\iiind Since $c \in \int_P C$ theorem~2.72(iv) gives $c \apart c^* \OR c^* \in
\int_P C$.

\iiind If $c \apart c^*$ then immediately $c \out b_id$.

\iiind Suppose $c^* \in \int_P C$.

\iiiind Note that $c^*,b_i,d \in b_id$,

\iiiind and by theorem~2.82(v) $d \out b_ib_{i+1}$, so $b_id \apart b_ib_{i+1}$,

\iiiind and $c^* \sim_{b_ib_{i+1},P} b_{i+2} \sim_{b_ib_{i+1},P} d$,

\iiiind so by theorem~2.23(vi) $c^* \sim_{b_i} d$,

\iiiind so by theorem~4.6(vii) $\seg{c^*}d \shorter \seg{b_i}{c^*};
\seg{b_i}d$,

\iiiind so by theorem~4.2(iii) $c^* \apart c \OR \seg cd \shorter
\seg{b_i}{c^*}; \seg{b_i}d$.

\iiiind so by theorem~4.122 $c^* \apart c \OR \exists j:\Z_n\ \seg cd \shorter
\seg{b_i}{b_j}$.

\iiind This shows that $c^* \in \int_P C \imp c^* \apart c \OR \exists j:\Z_n\
\seg cd \shorter \seg{b_i}{b_j}$.

\iiind Thus in both cases $c \out b_id \OR \exists j:\Z_n\ \seg cd \shorter
\seg{b_i}{b_j}$.

\iind This shows that $\forall i:\Z_n\ (c \out b_id \OR \exists j:\Z_n\ \seg cd
\shorter \seg{b_i}{b_j})$,

\iind so $\forall i:\Z_n\ c \out b_id \OR \exists i,j:\Z_n\ \seg cd \shorter
\seg{b_i}{b_j}$.

\iind Suppose $\forall i:\Z_n\ c \out b_id$.

\iiind Then $\forall i:\Z_n\ b_i \out cd$,

\iiind so $\forall i:\Z_n\ (b_i \sim_{cd,P} b_0 \OR b_i \simapart_{cd,P}
b_0)$.

\iiind Suppose $\forall i:\Z_n\ b_i \sim_{cd,P} b_0$.

\iiiind Construct the halfplane $X \equiv (cd,b_0)$.

\iiiind Then $\forall i:\Z_n\ b_i \in \int_P X$,

\iiiind so by theorem~2.104 $C \subseteq (X)$,

\iiiind so $c,d \in \int_P X$,

\iiiind which is not true.

\iiind This refutes $\forall i:\Z_n\ b_i \sim_{cd,P} b_0$.

\iiind Hence choose $k:\Z_n$ such that $b_k \simapart_{cd,P} b_0$.

\iiind Hence choose $j:\Z_n$ such that $b_j \simapart_{cd,P} b_{j+1}$.

\iiind Choose a point $e\from cd$ such that $\B(b_j,e,b_{j+1})$.

\iiind Then $c \sim_{b_jb_{j+1},P} b_{j+2} \sim_{b_jb_{j+1},P} d$,

\iiind and, since $b_j,b_{j+1} \out cd$, we have $b_jb_{j+1} \apart cd$,

\iiind so by theorem~2.23(vi) $c \sim_e d$,

\iiind so by theorem~4.6(vii) $\seg cd \shorter \seg ce; \seg de$,

\iiind so by theorem~4.76(vi) $\seg cd \shorter \seg c{b_j}; \seg c{b_{j+1}};
\seg d{b_j}; \seg d{b_{j+1}}$.

\iiind If $\seg cd \shorter \seg c{b_j}$, use theorem~4.122 to choose
$i:\Z_n$ such that $\seg cd \shorter \seg c{b_j} \shorter \seg{b_i}{b_j}$.

\iiind Similarly in all four cases $\exists i,j:\Z_n\ \seg cd \shorter
\seg{b_i}{b_j}$.

\iind This shows that $\forall i:\Z_n\ c \out b_id \imp \exists i,j:\Z_n\ \seg
cd \shorter \seg{b_i}{b_j}$.

\iind Thus in both cases $\exists i,j:\Z_n\ \seg cd \shorter \seg{b_i}{b_j}$.

\ind This shows that $\forall c,d\from\int_P C\ \exists i,j:\Z_n\ \seg cd
\shorter \seg{b_i}{b_j}$.

This proves the theorem. \qed }

\theorem 4.124. For any cells $C,D$ in a plane $P$, where $C$ is a pointed
cell with vertices $b_0,\ldots b_{n-1}$,
$$ \NOT(b_0,\ldots b_{n-1} \in \int_P D \and C \cong D). $$

\indentedlayout{

\proof

Consider any cells $C,D$ in a plane $P$, where $C$ is a pointed cell with
vertices $b_0,\ldots b_{n-1}$.

\ind Suppose $b_0,\ldots b_{n-1} \in \int_P D$ and $C \cong D$.

\iind We have $C \equiv ((b_0b_1,b_2), (b_1b_2,b_3), \ldots (b_{n-1}b_0,b_1))$.

\iind Choose contralinear points $a,b,c$ and contralinear points $a',b',c'$ in
$P$ such that $\triangle abc \cong \triangle{a'}{b'}{c'}$ and
$T_{abc}^{a'b'c'}(C,D)$; and abbreviate $T_{abc}^{a'b'c'}$ to $T$.

\iind Choose points $c_0,\ldots c_{n-1}\from P$ such that $\forall i:\Z_n\
T(b_i,c_i)$.

\iind Then $T(C,D')$ where $D' \equiv ((c_0c_1,c_2), (c_1c_2,c_3),
(c_{n-1}c_0,c_1))$, the pointed cell with vertices $c_0,\ldots c_{n-1}$.

\iind By theorem~4.117(ii) $D = D'$,

\iind so $b_0,\ldots b_{n-1} \in \int_P D'$.

\iind By theorem~4.87(vi) $\forall i,j:\Z_n\ \seg{b_i}{b_j} \cong
\seg{c_i}{c_j}$.

\iind Choose sequences $i_0,\ldots i_{n^2}$ and $j_0,\ldots j_{n^2}$ in $\Z_n$
as follows. Choose any $i_0,j_0$. Given $i_r,j_r$, choose $i_{r+1},j_{r+1}$ by
theorem~4.123 such that $\seg{b_{i_r}}{b_{j_r}} \shorter
\seg{c_{i_{r+1}}}{c_{j_{r+1}}}$.

\iind Then $\forall r:\set{0,\ldots n^2}\
\seg{b_{i_r}}{b_{j_r}} \shorter
\seg{c_{i_{r+1}}}{c_{j_{r+1}}} \cong \seg{b_{i_{r+1}}}{b_{j_{r+1}}}$.

\iind The sequence of pairs $(i_0,j_0),\ldots (i_{n^2},j_{n^2})$ must contain
repetitions; choose $p,q$ such that $p < q$ and $(i_p,j_p) = (i_q, j_q)$.

\iind Thus $\seg{b_{i_p}}{b_{j_p}} \shorter \seg{b_{i_q}}{b_{j_q}} =
\seg{b_{i_p}}{b_{j_p}}$.

\iind This is a contradiction.

\ind This shows that $\NOT(b_0,\ldots b_{n-1} \in \int_P D \and C \cong D)$.

This proves the theorem. \qed }

\theorem 4.125.
$\forall P\ \forall d\from P\ \forall^\#e,f\ \exists^\text{cl} a,b,c\from P\ (d
\in \int_P \tricell abc \and \seg ab, \seg bc, \seg ca \shorter \seg ef)$

\indentedlayout{

\proof

Consider any plane $P$, any point $d\from P$, and any separate points $e,f$.

\ind By theorem~4.38(ii) choose the midpoint $g$ of $e$ and $f$.

\ind By theorem~4.38(i) $\B(e,g,f)$,

\ind so by theorem~4.93(i) and theorem~4.94(iv) $\seg ef \equiv \seg eg + \seg
gf \cong \seg eg + \seg eg$.

\ind By theorem~2.7(iv) choose a point $a^* \from P$ such that $d \apart a^*$.

\ind By axiom~4.2 choose a point $a$ such that $\B(a^*,d,a)$ and $\seg eg
\cong \seg da$.

\ind Then $a \in a^*d \liesin P$.

\ind By theorem~1.4(ii) choose a point $b^*\from P$ such that $b^* \out da$.

\ind Then $b^* \apart d$,

\ind so by axiom~4.2 choose a point $b$ such that $\B(b^*,d,b)$ and
$\seg eg \cong \seg db$.

\ind Then $b \in b^*d \liesin P$ and $a \out b^*d = bd$, so $a \apart b$ and $d
\out ab$.

\ind Choose a point $c^*$ such that $\B(a,c^*,b)$.

\ind Then $c^* \in ab \liesin P$, so $c^* \apart d$.

\ind By axiom~4.2 choose a point $c$ such that $\B(c^*,d,c)$ and $\seg eg
\cong \seg dc$.

\ind Then $d \out ab = ac^*$,

\ind so $a \out c^*d = c^*c$,

\ind so $c \out ac^* = ab = c^*b$, so $b \out ac$ and $a \out bc$ and $c^* \out
ac,bc$.

\ind Since $\B(c^*,d,c)$ and $c^* \in ab$ and $d \out ab$, theorem~2.17(vii)
gives $d \sim_{ab,P} c$.

\ind Theorem~2.17(vii) also gives
$$\eqqalign\quad{
d &\sim_{ac,P} c^* &\text{since $\B(c^*,d,c)$ and $c^* \out ac$} \cr
&\sim_{ac,P} b &\text{since $\B(a,c^*,b)$ and $b \out ac$,} \cr
}$$

\ind and it also gives
$$\eqqalign\quad{
d &\sim_{bc,P} c^* &\text{since $\B(c^*,d,c)$ and $c^* \out bc$} \cr
&\sim_{bc,P} a &\text{since $\B(a,c^*,b)$ and $a \out bc$.} \cr
}$$

\ind Thus $d \in \int_P \tricell abc$.

\ind Then $d \out ab,bc,ca$,

\ind so by theorem~2.40(i) $d \out \seg ab$,

\ind so by theorem~4.96(v) $\seg ab \shorter \seg ad +
\seg db \cong \seg eg + \seg eg \cong \seg ef$

\ind and similarly $\seg bc, \seg ca \shorter \seg ef$.

\ind Thus $\exists^\text{cl} a,b,c\ (d \in \int_P \tricell abc \and \seg ab,
\seg bc, \seg ca \shorter \seg ef)$.

This shows that $\forall P\ \forall d\from P\ \forall^\#e,f\ \exists^\text{cl}
a,b,c\from P\ (d \in \int_P \tricell abc \and \seg ab, \seg bc, \seg ca \shorter
\seg ef)$. \qed }

\theorem 4.126. For any plane $P$,

\item{(i)} $\forall C:\cell(P)\ \forall d\from \int_P C\
\exists^\# e,f\ \forall d'\from P\ (\seg{d'}d \shorter \seg ef
\imp d' \in \int_P C)$

\item{(ii)} $\forall d\from P\ \forall^\# e,f\ \exists^\text{cl} a,b,c\from P\
(d \in \int_P \tricell abc \and \forall d'\from\int_P \tricell abc\ \seg{d'}d
\shorter \seg ef)$

\indentedlayout{

\proof

Consider any plane $P$.

\ind (i)

\ind Consider any cell $C\equiv((l_1,a_1),\ldots (l_n,a_n))$ in $P$ and any
point $d\from\int_P C$.

\iind Define points $b_1 \equiv \pi_{l_1}(d),\ \ldots\ b_n \equiv
\pi_{l_n}(d)$.

\iind Since $d \out l_1,\ldots l_n$ this means $d \apart b_1,\ldots b_n$.

\iind By theorem~4.12(i) choose separate points $e,f$ such that $\seg ef
\shorter \seg d{b_1}, \ldots \seg d{b_n}$.

\iind Consider any point $d'\from P$ such that $\seg{d'}d \shorter \seg ef$.

\iiind Then $\seg{d'}d \shorter \seg ef \shorter \seg d{b_1}, \ldots
\seg d{b_n}$,

\iiind so by theorem~4.72(iii), for each $i:\set{1,\ldots n}$, $d' \sim_{l_i,P}
d \sim_{l_i,P} a_i$,

\iiind so $d' \in \int_P C$.

\iind This shows that $\forall d'\from P\ ({\seg{d'}d \shorter \seg ef} \imp d'
\in \int_P C)$.

\iind Thus $\exists^\# e,f\ \forall d'\from P\ ({\seg{d'}d
\shorter \seg ef} \imp d' \in \int_P C)$.

\ind This shows that $\forall C:\cell(P)\ \forall d\from \int_P C\
\exists^\# e,f\ \forall d'\from P\ (\seg{d'}d \shorter \seg ef
\imp d' \in \int_P C)$.

\medbreak

\ind (ii)

\ind Consider any point $d\from P$ and any separate points $e,f$.

\iind By theorem~4.125 choose contralinear points $a,b,c\from P$ such that
$d \in \int_P \tricell abc$ and $\seg ab, \seg bc, \seg ca \shorter \seg ef$.

\iind Consider any point $d'\from\int_P \tricell abc$.

\iiind By theorem~4.121(ii) $\seg{d'}d \shorter \seg ab; \seg bc; \seg ca$,

\iiind so $\seg{d'}d \shorter \seg ef$.

\iind This shows that $\forall d'\from\int_P \tricell abc\ \seg{d'}d \shorter
\seg ef$.

\iind Thus $\exists^\text{cl} a,b,c\from P\ (d \in \int_P \tricell abc \and
\forall d'\from\int_P \tricell abc\ \seg{d'}d \shorter \seg ef)$.

\ind This shows that $\forall d\from P\ \forall^\# e,f\ \exists^\text{cl}
a,b,c\from P\ (d \in \int_P \tricell abc \and \forall d'\from\int_P \tricell
abc\ \seg{d'}d \shorter \seg ef)$.

This proves the theorem. \qed }

\theorem 4.127. $\forall P\ \forall C:\cell(P)\ (\inhab(C) \imp \newline
\forall
a\from P\ (\exists^\# c,d\ \NOT\,\exists b\ (\seg ab \shorter \seg cd \and b \in
\int_P C) \imp a \in \ext_P C))$

\indentedlayout{

\proof

Consider any plane $P$, any inhabited cell $C$ in $P$, and any point $a\from P$
such that $\exists^\# c,d\ \NOT\,\exists b\ (\seg ab \shorter \seg cd \and b \in
\int_P C)$.

\ind Choose such points $c,d$.

\ind Since $C$ is inhabited choose a point $b \in \int_P C$.

\ind The hypothesis excludes $\seg ab \shorter \seg cd$,

\ind so $\seg ab \longereq \seg cd \longer \seg cc$,

\ind so by theorem~4.4(iv) $a \apart b$.

\ind Choose a point $f$ such that $\B(c,f,d)$.

\ind By theorem~4.3(iv) choose the point $e$ such that $e \sim_a b$ and $\seg
ae \cong \seg cf$.

\ind By theorem~4.3(ii) $\seg ae \cong \seg cf \shorter \seg cd \shortereq \seg
ab$,

\ind so by theorem~4.3(v) $\B(a,e,b)$,

\ind so by theorem~2.72(xiii) $e \in \int_P C \OR a \in \ext_P C$,

\ind but the hypothesis excludes $e \in \int_P C$,

\ind so in fact $a \in \ext_P C$.

This shows that $\forall P\ \forall C:\cell(P)\ (\inhab(C) \imp \newline \forall
a\from P\ (\exists^\# c,d\ \NOT\,\exists b\ (\seg ab \shorter \seg cd \and b \in
\int_P C) \imp a \in \ext_P C))$. \qed }

\theorem 4.128.

\item{(i)} $\forall P,P'\ \forall C:\cell(P)\ \forall
C':\cell(P')\ (C \cong C' \and \bounded(C) \imp \bounded(C'))$

\item{(ii)} $\forall P,P'\ \forall U:\poly(P)\ \forall
U':\poly(P')\ (U \cong U' \and \bounded(U) \imp \bounded(U'))$

\indentedlayout{

\proof

(i)

Consider any planes $P,P'$ and any cells $C$ in $P$ and $C'$ in $P'$ such that
$C \cong C'$ and $C$ is bounded.

\ind Choose contralinear $d,e,f\from P$ and contralinear $d',e',f'\from P'$
such that $\triangle def \cong \triangle{d'}{e'}{f'}$ and
$T_{def}^{d'e'f'}(C,C')$.

\ind Choose contralinear $a_1,b_1,c_1$, \dots contralinear $a_k,b_k,c_k$ in
$P$ such that $(C) \subseteq (\tricell{a_1}{b_1}{c_1}, \ldots
\tricell{a_k}{b_k}{c_k})$.

\ind For each $r:\set{1,\ldots k}$, choose the points $a'_r,b'_r,c'_r\from P'$
such that $T_{def}^{d'e'f'}(a_r,a'_r)$ and $T_{def}^{d'e'f'}(b_r,b'_r)$ and
$T_{def}^{d'e'f'}(c_r,c'_r)$.

\ind For each $r$, by theorem~4.87(x), $a'_r,b'_r,c'_r$ are contralinear.

\ind For each $r$, by theorem~4.117(xii),
$T_{def}^{d'e'f'}(\tricell{a_r}{b_r}{c_r},\tricell{a'_r}{b'_r}{c'_r})$,

\ind so by theorem~4.117(xi) $(C') \subseteq
(\tricell{a'_1}{b'_1}{c'_1}, \ldots \tricell{a'_k}{b'_k}{c'_k})$,

\ind so $C'$ is bounded.

This shows that $\forall P,P'\ \forall C:\cell(P)\ \forall C':\cell(P')\ (C
\cong C' \and \bounded(C) \imp \bounded(C'))$.

\medbreak

(ii)

Consider any planes $P,P'$ and any polygons $U\equiv(C_1,\ldots C_m)$ in $P$ and
$U'\equiv(C'_1,\ldots C'_m)$ in $P'$ such that $U \cong U'$ and $U$ is bounded.

\ind By theorem~2.92(ii) $C_1,\ldots C_m$ are bounded,

\ind so by part~(i) $C'_1,\ldots C'_m$ are bounded,

\ind so by theorem~2.92(ii) $U'$ is bounded.

This shows that $\forall P,P'\ \forall U:\poly(P)\ \forall U':\poly(P')\ (U
\cong U' \and \bounded(U) \imp \bounded(U'))$. \qed }

\defn A polygon $U$ in a plane $P$ is \i{circle-bounded}, $\lbounded(U)$, iff
\newline
$\exists b,c,d\ \forall a\from\int_P U\ \seg ab \shorter \seg cd$ or
equivalently iff $\exists b\ \exists^\# c,d\ \forall a\from\int_P U\ \seg ab
\shorter \seg cd$.

A cell $C$ in a plane is \i{circle-bounded}, $\lbounded(C)$, iff the polygon
$(C)$ is.

\theorem 4.129. For any plane $P$,

\item{(i)} the two definitions of circle-bounded are equivalent

\item{(ii)} $\forall U,V:\poly(P)\ (U \subseteq V \and \lbounded(V) \imp
\lbounded(U))$

\item{(iii)} $\forall U,V:\poly(P)\ (\lbounded(U \cup V) \iff \lbounded(U) \and
\lbounded(V))$

\item{(iv)} $\forall^\text{cl} a,b,c \from P\ \lbounded(\tricell abc)$

\item{(v)} $\forall U:\poly(P)\ (\bounded(U) \imp \lbounded(U))$

\item{(vi)} $\forall C:\cell(P)\
(\inhab(C) \and \lbounded(C) \imp \forall^\# a,b\from P\ \exists c\from\ext_P C\
\B(a,b,c))$

\indentedlayout{

\proof

Consider any plane $P$.

\ind (i)

\ind Consider any polygon $U$ in $P$.

\iind Suppose $\exists b,c,d\ \forall a\from\int_P U\ \seg ab \shorter \seg cd$.

\iiind Choose such points $b,c,d$.

\iiind Choose a point $d'$ such that $c \apart d'$.

\iiind Then by theorem~4.4(v) $c \apart d \OR \seg cd \shorter \seg c{d'}$.

\iiind If $c \apart d$ then
$\exists b\ \exists^\# c,d\ \forall a\from\int_P U\ \seg ab \shorter \seg cd$.

\iiind If $\seg cd \shorter \seg c{d'}$ then
$\forall a\from\int_P U\ \seg ab \shorter \seg cd \shorter \seg c{d'}$, so
\newline $\exists b\ \exists^\# c,d\ \forall a\from\int_P U\ \seg ab \shorter
\seg cd$.

\iiind Thus in both cases $\exists b\ \exists^\# c,d\ \forall a\from\int_P U\
\seg ab \shorter \seg cd$.

\iind This shows that if $\exists b,c,d\ \forall a\from\int_P U\ \seg ab
\shorter \seg cd$ then
$\exists b\ \exists^\# c,d\ \forall a\from\int_P U\ \seg ab \shorter \seg cd$.

\iind The converse is immediate.

\ind This shows that the two definitions of circle-bounded are equivalent.

\medbreak

\ind (ii)

\ind Consider any polygons $U,V$ in $P$ such that $U \subseteq V$ and $V$ is
circle-bounded.

\iind Choose points $b,c,d$ such that $c \apart d$ and
$\forall a\from\int_P V\ \seg ab \shorter \seg cd$.

\iind Choose any separate points $e,f$.

\iind Consider any point $a\from\int_P U$.

\iiind By theorem~4.126(ii) choose contralinear points $a^*,b^*,c^*\from P$
such that $a \in \int_P \tricell{a^*}{b^*}{c^*}$ and $\forall a'\from\int_P
\tricell{a^*}{b^*}{c^*}\ \seg{a'}a \shorter \seg ef$.

\iiind Since $U \subseteq V$ choose a point $a'$ such that $a' \in
\int_P \tricell{a^*}{b^*}{c^*}$ and $a' \in \int_P V$.

\iiind Then $\seg{a'}a \shorter \seg ef$ and $\seg{a'}b \shorter
\seg cd$,

\iiind so by theorem~4.96(iv) $\seg ab \shorter \seg ef + \seg cd$.

\iind This shows that $\forall a\from\int_P U\ \seg ab \shorter \seg ef + \seg
cd$.

\iind Thus $U$ is circle-bounded.

\ind This shows that $\forall U,V:\poly(P)\ (U \subseteq V \and \lbounded(V)
\imp \lbounded(U))$.

\medbreak

\ind (iii)

\ind Consider any polygons $U,V$ in $P$.

\iind Since $U,V \subseteq U \cup V$, part~(i) gives $\lbounded(U \cup V) \imp
\lbounded(U) \and \lbounded(V)$.

\iind Suppose $U$ and $V$ are circle-bounded.

\iiind Choose points $b_1,c_1,d_1$ such that $\forall a\from \int_P U\ \seg
a{b_1} \shorter \seg{c_1}{d_1}$,

\iiind and choose points $b_2,c_2,d_2$ such that $c_2 \apart d_2$ and \newline
$\forall a\from \int_P V\ \seg a{b_2} \shorter \seg{c_2}{d_2}$.

\iiind By theorem~4.12(ii) choose points $c_0,d_0$ such that
$\seg{b_1}{b_2} \shorter \seg{c_0}{d_0}$.

\iiind By theorem~4.4(i) (positive line segments), $c_0 \apart d_0$.

\iiind By theorem~4.12(ii) choose points $e,f$ such that $\seg{c_1}{d_1},
\seg{c_2}{d_2} + \seg{c_0}{d_0} \shorter \seg ef$.

\iiind Consider any point $a\from \int_P U \cup V$.

\iiiind By theorem~2.87(i) $a \in \int_P U \OR a \in \int_P V$.

\iiiind If $a \in \int_P U$ then $\seg a{b_1} \shorter \seg{c_1}{d_1} \shorter
\seg ef$.

\iiiind If $a \in \int_P V$ then $\seg a{b_2} \shorter \seg{c_2}{d_2}$, so by
theorem~4.96(iv) $\seg a{b_1} \shorter \seg{c_2}{d_2} + \seg{c_0}{d_0} \shorter
\seg ef$.

\iiiind Thus in both cases $\seg a{b_1} \shorter \seg ef$.

\iiind This shows that $\forall a\from\int_P U \cup V\ \seg a{b_1}
\shorter \seg ef$,

\iiind so $U \cup V$ is circle-bounded.

\iind This shows that $\lbounded(U) \and \lbounded(V) \imp
\lbounded(U \cup V)$.

\ind This shows that $\forall U,V:\poly(P)\ (\lbounded(U \cup V) \iff
\lbounded(U) \and \lbounded(V))$.

\medbreak

\ind (iv)

\ind Consider any contralinear points $a,b,c\from P$.

\iind By theorem~2.79(iii) choose a point $d \in \int_P \tricell abc$.

\iind By theorem~4.12(ii) choose points $e,f$ such that $\seg ab, \seg bc,
\seg ca \shorter \seg ef$.

\iind By theorem~4.121(ii) $\forall d'\from \int_P \tricell abc\ \seg d{d'}
\shorter \seg ab; \seg bc; \seg ca$,

\iind so $\forall d'\from \int_P \tricell abc\ \seg d{d'}
\shorter \seg ef$.

\iind Thus $\exists d,e,f\ \forall d'\from \int_P \tricell abc\ \seg d{d'}
\shorter \seg ef$,

\iind i.e., $\tricell abc$ is circle-bounded.

\ind This shows that $\forall^\text{cl} a,b,c \from P\ \lbounded(\tricell
abc)$.

\medbreak

\ind (v)

\ind Consider any bounded polygon $U$ in $P$.

\iind Choose contralinear points $a_1,b_1,c_1$, \dots, contralinear points
$a_n,b_n,c_n$ in $P$ such that $U \subseteq (\tricell{a_1}{b_1}{c_1},\ldots
\tricell{a_n}{b_n}{c_n})$.

\iind By part~(iv) the cells $\tricell{a_1}{b_1}{c_1},\ldots
\tricell{a_n}{b_n}{c_n}$ are all circle-bounded,

\iind and hence so are the polygons $(\tricell{a_1}{b_1}{c_1}),\ldots
(\tricell{a_n}{b_n}{c_n})$,

\iind and hence by part~(iii) so is $(\tricell{a_1}{b_1}{c_1}) \cup \cdots \cup
(\tricell{a_n}{b_n}{c_n}) = (\tricell{a_1}{b_1}{c_1},\ldots
\tricell{a_n}{b_n}{c_n})$,

\iind and hence by part~(ii) so is $U$.

\ind This shows that
$\forall P\ \forall U:\poly(P)\ (\bounded(U) \imp \lbounded(U))$.

\medbreak

\ind (vi)

\ind Consider any inhabited, circle-bounded cell $C$ in $P$ and any separate
points $a,b\from P$.

\iind Choose points $d,e,f$ such that $e \apart f$ and $\forall d'\from\int_P
C\ \seg{d'}d \shorter \seg ef$.

\iind Choose a point $c_1$ such that $\B(a,b,c_1)$.

\iind By axiom~4.2 choose a point $c_2$ such that $\B(a,c_1,c_2)$ and
$\seg{c_1}{c_2} \cong 5\cdot\seg ef$.

\iind Then $\B_4(a,b,c_1,c_2)$, so $\B(a,b,c_2)$.

\iind Now $4\cdot\seg ef \shorter 5\cdot\seg ef \cong \seg{c_1}{c_2}$,

\iind so by theorem~4.96(i) $2\cdot\seg ef \shorter \seg d{c_1} \OR 2\cdot\seg
ef \shorter \seg d{c_2}$.

\iind Choose $c$ as $c_1$ or $c_2$, such that $2\cdot\seg ef \shorter \seg dc$.

\iind Thus $\B(a,b,c)$, so $c \in ab \liesin P$.

\iind Consider any point $d'$ such that $\seg c{d'} \shorter \seg ef$ and $d'
\in \int_P C$.

\iiind Then, by the choice of $f$, $\seg{d'}d \shorter \seg ef$,

\iiind so by theorem~4.96(iv) $\seg dc \shorter 2\cdot\seg ef$,

\iiind contrary to what was shown above.

\iind This shows that $\NOT\,\exists d'\ (\seg c{d'} \shorter \seg ef \and d'
\in \int_P C)$,

\iind so $\exists^\# e,f\ \NOT\,\exists d'\ (\seg c{d'} \shorter \seg ef \and d'
\in \int_P C)$,

\iind so by theorem~4.127 $c \in \ext_P C$.

\iind Thus $\exists c\from \ext_P C\ \B(a,b,c)$.

\ind This shows that $\forall C:\cell(P)\
(\inhab(C) \and \lbounded(C) \imp \forall^\# a,b\from P\ \exists c\from\ext_P C\
\B(a,b,c))$.

This proves the theorem. \qed }

\theorem 4.130.

\item{(i)} $\forall P\ \forall^\text{cl} a,b,c\from P\ \forall d\from P\
(d \apart a \and d \notin \ext_P \tricell abc \imp \exists d' \from bc\ ({d
\sim_a d'} \and \NOT\B(a,d',d) \and \NOT\B(d',b,c) \and \NOT\B(b,c,d')))$

\item{(ii)} $\forall P\ \forall^\text{cl} a,b,c\from P\ \forall d\from P\
(d \notin \ext_P \tricell abc \imp \seg ad \shortereq \seg ab;\seg ac)$

\item{(iii)} $\forall P\ \forall^\text{cl} a,b,c\from P\ \forall^\# d,e\from
P\ (de \apart ab,bc,ca \and d,e \notin \ext_P \tricell abc \imp \seg de \shorter
\seg ab;\seg bc;\seg ca)$

\item{(iv)} $\forall P\ \forall^\text{cl} a,b,c\from P\ \forall^\text{cl}
d,e,f\from P\ (\tricell def \subset \tricell abc \imp \seg de \shorter \seg ab;
\seg bc; \seg ca \and \seg ef \shorter \seg ab; \seg bc; \seg ca \and \seg fd
\shorter \seg ab; \seg bc; \seg ca)$

\item{(v)} $\forall P\ \forall^\text{cl} a,b,c\from P\
\forall^\text{cl} d,e,f\from P\ (\tricell abc \cong \tricell def \and \tricell
def \subseteq \tricell abc \imp \tricell abc = \tricell def)$

\indentedlayout{

\proof

(i)

Consider any plane $P$ and any points $a,b,c,d \from P$ such that $a,b,c$ are
contralinear and $d \apart a$ and $d \notin \ext_P \tricell abc$.

\ind By theorem~2.79(iii) $\tricell abc$ is inhabited and by theorem~4.129(iv)
it is circle-bounded,

\ind so by theorem~4.129(vi) choose a point $d^* \from \ext_P \tricell abc$
such that $\B(a,d,d^*)$.

\ind Thus $d^* \simapart_{ab,P} c \OR d^* \simapart_{bc,P} a \OR d^*
\simapart_{ca,P} b$.

\ind Suppose $d^* \simapart_{ab,P} c$.

\iind Then $d^* \in P$ and $d^* \out ab$, so by theorem~2.17(vii) $d \sim_{ab,P}
d^* \simapart_{ab,P} c$,

\iind so $d \in \ext_P \tricell abc$,

\iind contrary to hypothesis.

\ind This rules out $d^* \simapart_{ab,P} c$.

\ind Similarly we rule out $d^* \simapart_{ca,P} b$.

\ind Thus in fact $d^* \simapart_{bc,P} a$,

\ind so choose a point $d' \from bc$ such that $\B(a,d',d^*)$.

\ind Then $d' \in P$ and $d \sim_a d'$.

\ind Suppose $\B(a,d',d)$.

\iind Since $a \out bc$ theorem~2.17(viii) gives $d \simapart_{bc,P} a$,

\iind so $d \in \ext_P \tricell abc$,

\iind contrary to hypothesis.

\ind This shows that $\NOT\B(a,d',d)$.

\ind Suppose $\B(d',b,c)$.

\iind Since $c \out ab$ theorem~2.17(viii) gives $d' \simapart_{ab,P} c$,

\iind so $d' \out ab$ and by theorem~2.23(vii) $d \sim_{ab,P} d'
\simapart_{ab,P} c$,

\iind so $d \in \ext_P \tricell abc$,

\iind contrary to hypothesis.

\ind This shows that $\NOT\B(d',b,c)$.

\ind Similarly $\NOT\B(b,c,d')$.

\ind Thus $\exists d' \from bc\ (d \sim_a d' \and \NOT\B(a,d',d) \and
\NOT\B(d',b,c) \and \NOT\B(b,c,d'))$.

This shows that $\forall P\ \forall^\text{cl} a,b,c\from P\ \forall d\from P\ (d
\apart a \and d \notin \ext_P \tricell abc \imp \exists d' \from bc\ ({d \sim_a
d'} \and \NOT\B(a,d',d) \and \NOT\B(d',b,c) \and \NOT\B(b,c,d')))$.

\medbreak

(ii)

Consider any plane $P$ and any points $a,b,c,d\from P$ such that $a,b,c$ are
contralinear and $d \notin \ext_P \tricell abc$.

\ind By theorem~4.4(v) (positive line segments) $a \apart d \OR \seg ad
\shorter \seg ab$.

\ind Suppose $a \apart d$.

\iind By part~(i) choose a point $d' \from bc$ such that $d \sim_a d'$ and
$\NOT\B(a,d',d)$ and $\NOT\B(d',b,c)$ and $\NOT\B(b,c,d')$.

\iind Suppose $\seg a{d'} \shorter \seg ad$.

\iiind Then by theorem~4.3(v) $\B(a,d',d)$,

\iiind which is not true.

\iind This shows that $\seg ad \shortereq \seg a{d'}$.

\iind By theorem~4.76(vii) $\seg a{d'} \shortereq \seg ab; \seg ac$.

\iind Thus $\seg ad \shortereq \seg a{d'} \shortereq \seg ab;\seg ac$.

\ind This shows that $a \apart d \imp \seg ad \shortereq \seg ab;\seg ac$.

\ind Thus in both cases $\seg ad \shortereq \seg ab;\seg ac$.

This shows that $\forall P\ \forall^\text{cl} a,b,c\from P\ \forall d\from P\ (d
\notin \ext_P \tricell abc \imp \seg ad \shortereq \seg ab;\seg ac)$.

\medbreak

(iii)

Consider any plane $P$, any contralinear points $a,b,c\from P$, and any separate
points $d,e\from P$, such that $de \apart ab,bc,ca$ and $d,e \notin \ext_P
\tricell abc$.

\ind By theorem~2.8(iii) choose a point $f$ such that $\B(d,f,e)$ and $f \out
ab,bc,ca$.

\ind Then $f \in de \liesin P$, so by theorem~2.72(viii) $f \in \int_P \tricell
abc \OR f \in \ext_P \tricell abc$.

\ind Suppose $f \in \ext_P \tricell abc$.

\iind By theorem~2.72(xiv) $d;e \in \ext_P \tricell abc$,

\iind contrary to hypothesis.

\ind This rules out $f \in \ext_P \tricell abc$.

\ind Thus in fact $f \in \int_P \tricell abc$.

\ind Hence by theorem~2.59(xi) choose a point $g \from de$ such that
$\B(a,g,b) \OR \B(b,g,c) \OR \B(c,g,a)$.

\ind Suppose $\B(a,g,b)$.

\iind By theorem~2.23(ix) $g \sim_d e \OR g \sim_e d$.

\iind Suppose $g \sim_d e$.

\iiind Suppose $\seg dg \shorter \seg de$.

\iiiind Then by theorem~4.3(v) $\B(d,g,e)$.

\iiiind Since $de \apart ab$ we have $d;e \out ab$,

\iiiind so by theorem~2.17(viii) $d \simapart_{ab,P} e$,

\iiiind so $d;e \simapart_{ab,P} c$,

\iiiind so $d;e \in \ext_P \tricell abc$,

\iiiind contrary to hypothesis.

\iiind This shows that $\seg de \shortereq \seg dg$.

\iiind By theorem~4.76(vi) $\seg dg \shorter \seg ad; \seg bd$.

\iiind By part~(ii) $\seg ad \shortereq \seg ab; \seg ca$ and $\seg bd
\shortereq \seg ab; \seg bc$.

\iiind Thus $\seg de \shorter \seg ab; \seg bc; \seg ca$.

\iind This shows that $g \sim_d e \imp \seg de \shorter \seg ab; \seg bc; \seg
ca$.

\iind Similarly we show $g \sim_e d \imp \seg de \shorter \seg ab; \seg bc;
\seg ca$.

\iind Thus in either case $\seg de \shorter \seg ab; \seg bc; \seg ca$.

\ind This shows that $\B(a,g,b) \imp \seg de \shorter \seg ab; \seg bc; \seg
ca$.

\ind Similarly $\B(b,g,c)$ and $\B(c,g,a)$ also imply
$\seg de \shorter \seg ab; \seg bc; \seg ca$.

\ind Thus in all three cases $\seg de \shorter \seg ab; \seg bc; \seg ca$.

This shows that $\forall P\ \forall^\text{cl} a,b,c\from P\ \forall^\# d,e\from
P\ (de \apart ab,bc,ca \and d,e \notin \ext_P \tricell abc \imp \seg de \shorter
\seg ab;\seg bc;\seg ca)$.

\medbreak

(iv)

Consider any plane $P$, any contralinear points $a,b,c\from P$, and any
contralinear points $d,e,f\from P$, such that $\tricell def \subset \tricell
abc$.

\ind Then $\tricell def \subseteq \tricell abc$ and $\tricell def \subsetll
\tricell abc$.

\ind By theorem~2.76(ii) $d,e,f \notin \ext_P \tricell abc$,

\ind and by theorem~2.76(i) $a;b;c \in \ext_P \tricell def$.

\ind Suppose $a \in \ext_P \tricell def$.

\iind Then $a \simapart_{de,P} f \OR a \simapart_{ef,P} d \OR a
\simapart_{fd,P} e$.

\iind Suppose $a \simapart_{de,P} f$.

\iiind Then $a \out de$, so $ab,ac \apart de$.

\iiind Also, by theorem~2.18(iii) $de \apart bc \OR a \simapart_{bc,P} f$.

\iiind But $a \simapart_{bc,P} f$ would imply $f \in \ext_P \tricell abc$,
which is not so.

\iiind Thus in fact $de \apart bc$.

\iiind Hence by part~(iii) $\seg de \shorter \seg ab; \seg bc; \seg ca$.

\iind This shows that $a \simapart_{de,P} f \imp \seg de \shorter \seg ab;
\seg bc; \seg ca$.

\iind Similarly $a \simapart_{ef,P} d$ and $a \simapart_{fd,P} e$ imply the
same conclusion.

\iind Thus in all three cases $\seg de \shorter \seg ab; \seg bc; \seg ca$.

\ind This shows that $a \in \ext_P \tricell def \imp
\seg de \shorter \seg ab; \seg bc; \seg ca$.

\ind Similarly $b \in \ext_P \tricell def$ and $c \in \ext_P \tricell def$
imply the same conclusion.

\ind Thus in all three cases $\seg de \shorter \seg ab; \seg bc; \seg ca$.

\ind Similarly $\seg ef \shorter \seg ab; \seg bc; \seg ca$ and
$\seg fd \shorter \seg ab; \seg bc; \seg ca$.

This shows that $\forall P\ \forall^\text{cl} a,b,c\from P\ \forall^\text{cl}
d,e,f\from P\ (\tricell def \subset \tricell abc \imp \seg de \shorter \seg ab;
\seg bc; \seg ca \and \seg ef \shorter \seg ab; \seg bc; \seg ca \and \seg fd
\shorter \seg ab; \seg bc; \seg ca)$.

\medbreak

(v)

Consider any plane $P$, any contralinear points $a,b,c\from P$, and any
contralinear points $d,e,f\from P$, such that $\tricell abc \cong \tricell def$
and $\tricell def \subseteq \tricell abc$.

\ind Suppose $\tricell def \subsetll \tricell abc$.

\iind Then $\tricell def \subset \tricell abc$,

\iind so by part~(iv) $\seg de \shorter \seg ab; \seg bc; \seg ca$ and $\seg ef
\shorter \seg ab; \seg bc; \seg ca$ and $\seg fd \shorter \seg ab; \seg bc;
\seg ca$.

\iind By theorem~4.121(iv) $\triangle abc \cong \triangle def$,

\iind so $\seg ab \shorter \seg ab; \seg bc; \seg ca$ and $\seg bc
\shorter \seg ab; \seg bc; \seg ca$ and $\seg ca \shorter \seg ab; \seg bc;
\seg ca$.

\iind Of course, $\seg ab \shorter \seg ab$ is impossible.

\iind Suppose $\seg ab \shorter \seg bc$.

\iiind Now $\seg bc \shorter \seg ab$ and $\seg bc \shorter \seg bc$ are
impossible,

\iiind so $\seg bc \shorter \seg ca$.

\iiind Then $\seg ca \shorter \seg ab$ and $\seg ca \shorter \seg bc$ and
$\seg ca \shorter \seg ca$ are all impossible.

\iind This rules out $\seg ab \shorter \seg bc$.

\iind Similarly we rule out $\seg ab \shorter \seg ca$.

\iind This is a contradiction.

\ind This rules out $\tricell def \subsetll \tricell abc$,

\ind so $\tricell abc \subseteq \tricell def$,

\ind so $\tricell abc = \tricell def$.

This shows that $\forall P\ \forall^\text{cl} a,b,c\from P\ \forall^\text{cl}
d,e,f\from P\ (\tricell abc \cong \tricell def \and \tricell def \subseteq
\tricell abc \imp \tricell abc = \tricell def)$. \qed }

\theorem 4.131.
$$\eqalign{
\forall P\ \forall^\# a,b,c,d\from P\ \forall e\from P\ (&d \apart e \and
a \sim_{bc,P} d \and c \sim_{ab,P} d \and \NOT\, e \simapart_{ab,P} d \and
\cr&
\NOT\, e \simapart_{bc,P} d \and
\NOT\, e \simapart_{da,P} b \and \NOT\, e \simapart_{dc,P} b \imp
\seg de \shortereq \seg da; \seg db; \seg dc).
}$$

\indentedlayout{

\proof

Consider any plane $P$ and points $a,b,c,d,e\from P$ such that
$\apart\!(a,b,c,d)$ and $d \apart e$ and $a \sim_{bc,P} d$ and $c \sim_{ab,P} d$
and $\NOT\, e \simapart_{ab,P} d$ and $\NOT\, e \simapart_{bc,P} d$ and $\NOT\,
e \simapart_{da,P} b$ and $\NOT\, e \simapart_{dc,P} b$.

\ind Abbreviate the desired conclusion $\seg de \shortereq \seg da; \seg db;
\seg dc$ to $\CONC$.

\ind We have $d \out ab$, so $b \out da$.

\ind Since $a \sim_{bc,P} d$ and $c \sim_{ab,P} d$ theorem~2.24(ii) gives $a
\simapart_{db,P} c$.

\ind Suppose $e \out db$.

\iind Then $e \sim_{db,P} a \OR e \sim_{db,P} c$,

\iind so $e \notin \ext_P \tricell dab \OR e \notin \ext_P \tricell dbc$,

\iind so by theorem~4.130(ii) $\seg de \shortereq \seg da; \seg db; \seg dc$,
i.e., $\CONC$.

\ind This shows that $e \out db \imp \CONC$.~(1)

\ind Suppose $e \in db$.

\iind Suppose $\seg de \longer \seg db$.

\iiind By theorem~4.4(i) $d \apart e$,

\iiind so $e \sim_{d,db} b \OR e \simapart_{d,db} b$.

\iiind so $e \sim_d b \OR \B(e,d,b)$.

\iiind Suppose $\B(e,d,b)$.

\iiiind Since $b \out da$ theorem~2.17(viii) gives $e \simapart_{da,P} b$,

\iiiind contrary to hypothesis.

\iiind This rules out $\B(e,d,b)$.

\iiind So in fact $e \sim_d b$,

\iiind so by theorem~4.3(v) $\B(d,b,e)$,

\iiind so, since $d \out ab$, theorem~2.17(viii) gives $d \simapart_{ab,P} e$,

\iiind contrary to hypothesis.

\iind This shows that $\seg de \shortereq \seg db$.

\ind This shows that $e \in db \imp \seg de \shortereq \seg db$.~(2)

\ind Construct the projection $f_1 \equiv \pi_{ab}(d)$.

\ind Since $d \out ab$ we have $f_1 \apart d$.

\ind Suppose $f_1 \sim_b a$.

\iind Thus $d \out ab = bf_1$, so $f_1 \out db$, so $df_1
\apart db$,

\iind so $df_1 \meets_d db$,

\iind so $b \out df_1$ and $e \out df_1; db$,

\iind so $e \sim_{df_1,P} b \OR e \simapart_{df_1,P} b \OR e \out db$.

\iind Suppose $e \simapart_{df_1,P} b$.

\iiind Then choose a point $g \from df_1$ such that $\B(e,g,b)$.

\iiind Since $b \out da$ theorem~2.17(xii) gives $b \sim_{da,P} g \OR b
\simapart_{da,P} e$,

\iiind but $b \simapart_{da,P} e$ is excluded by hypothesis, so in fact
$b \sim_{da,P} g$,

\iiind so $g \out da$, so $g \apart d$,

\iiind so $b \out df_1 = dg$,

\iiind so $d \out gb = eb$,

\iiind so $e \out db$.

\iind This shows that $e \simapart_{df_1,P} b \imp e \out db$.

\iind Thus in fact $e \sim_{df_1,P} b \OR e \out db$.

\ind This shows that $f_1 \sim_b a \imp e \sim_{df_1,P} b \OR e \out db$.~(3)

\ind Similarly construct the projection $f_2 \equiv \pi_{bc}(d)$.

\ind Since $d \out bc$ we have $f_2 \apart d$,

\ind and (as in (3)) $f_2 \sim_b c \imp e \sim_{df_2,P} b \OR e \out db$.~($3'$)

\ind Suppose $f_1 \sim_b a$ and $e \sim_{db,P} a$ and $e \sim_{df_1} b$.

\iind Since $f_1 \sim_b a$ and $a \out db$, theorem~2.23(vii) gives $f_1
\sim_{db,P} a \sim_{db,P} e$.

\iind Note that $d \out ab = f_1b$, so $d,f_1,b$ are contralinear.

\iind By hypothesis $\NOT\, e \simapart_{ab,P} d$, i.e., $\NOT\, e
\simapart_{f_1b,P} d$.

\iind Together with $e \sim_{df_1,P} b$ this gives $e \notin \ext_P
\tricell d{f_1}b$,

\iind so by theorem~4.130(ii) $\seg de \shortereq \seg d{f_1}; \seg db$.

\iind But by theorem~4.48(ii) $\seg d{f_1} \shortereq \seg db$.

\iind So in fact $\seg de \shortereq \seg db$.

\ind This shows that $f_1 \sim_b a \and e \sim_{db,P} a \and e \sim_{df_1} b
\imp \seg de \shortereq \seg db$.~(4)

\ind Similarly $f_2 \sim_b c \and e \sim_{db,P} c \and e \sim_{df_2} b \imp
\seg de \shortereq \seg db$.~($4'$)

\ind Note that the angles $\angle dba$ and $\angle dbc$ are contralinear, and
$(\angle dba,\angle dbc)$ is subsupplementary, since $a \sim_{bc,P} d$ and $c
\sim_{ab,P} d$,

\ind so by theorem~4.102(vi) $\angle dba$ or $\angle dbc$ is acute.

\ind Suppose $\angle dba$ is acute.

\iind Since $ab \perp_{f_1} df_1$, theorem~4.62(i) gives $f_1 \sim_b a$,

\iind so, by (3), $e \sim_{df_1,P} b \OR e \out db$.

\iind Recall that (1) says $e \out db \imp \CONC$.

\iind Suppose $e \sim_{df_1,P} b$.

\iiind Construct the midpoint $g$ of $b$ and $c$.

\iiind Since $d \out bc$ and $g \in bc$, we have $d \apart g$.

\iiind Also $g \apart b$, so by theorem~2.23(ix) $f_2 \sim_b g \OR f_2 \sim_g
b$.

\iiind Suppose $f_2 \sim_b g$.

\iiiind Since $\B(b,g,c)$ theorem~2.23(iii) gives $f_2 \sim_b g \sim_b c$,

\iiiind so, by ($3'$), $e \sim_{df_2,P} b \OR e \out db$.

\iiiind By (1), $e \out db \imp \CONC$.

\iiiind Suppose $e \sim_{df_2,P} b$.

\iiiiind By (2), $e \in db \imp \seg de \shortereq \seg db$.

\iiiiind Suppose $e \out db$.

\iiiiiind Since $a \simapart_{db,P} c$ this gives $e \sim_{db,P} a \OR e
\sim_{db,P} c$.

\iiiiiind (4) gives $e \sim_{db,P} a \imp \seg de \shortereq \seg db$.

\iiiiiind ($4'$) gives $e \sim_{db,P} c \imp \seg de \shortereq \seg db$.

\iiiiiind Thus $\seg de \shortereq \seg db$ in both cases.

\iiiiind This shows that $e \out db \imp \seg de \shortereq \seg db$.

\iiiiind Hence by theorem~0.1 $\seg de \shortereq \seg db$,

\iiiiind and hence $\CONC$ holds.

\iiiind This shows that $e \sim_{df_2,P} b \imp \CONC$.

\iiiind Hence $\CONC$ holds in both cases.

\iiind This shows that $f_2 \sim_b g \imp \CONC$.

\iiind Suppose $f_2 \sim_g b$.

\iiiind By theorem~4.62(i) $\angle dgb$ is acute,

\iiiind i.e., $\angle dgb \smaller \angle dgc$,

\iiiind so by theorem~4.24(i) (side-side-side) $\seg db \shorter \seg dc$.

\iiiind By (2), $e \in db \imp \seg de \shortereq \seg db \shorter \seg dc$.

\iiiind Suppose $e \out db$.

\iiiiind Since $a \simapart_{db,P} c$ this gives $e \sim_{db,P} a \OR e
\sim_{db,P} c$.

\iiiiind By (4), $e \sim_{db,P} a \imp \seg de \shortereq \seg db \shorter \seg
dc$.

\iiiiind Suppose $e \sim_{db,P} c$.

\iiiiiind By hypothesis $\NOT\, e \simapart_{bc,P} d$ and $\NOT\, e
\simapart_{dc,P} b$,

\iiiiiind so $e \notin \ext_P \tricell dbc$,

\iiiiiind so by theorem~4.130(ii) $\seg de \shortereq \seg db;\seg dc$,

\iiiiiind and in both cases $\seg de \shortereq \seg dc$.

\iiiiind This shows that $e \sim_{db,P} c \imp \seg de \shortereq \seg dc$.

\iiiiind Hence $\seg de \shortereq \seg dc$ in both cases.

\iiiind This shows that $e \out db \imp \seg de \shortereq \seg dc$.

\iiiind Hence by theorem~0.1 $\seg de \shortereq \seg dc$,

\iiiind and hence $\CONC$ holds.

\iiind This shows that $f_2 \sim_g b \imp \CONC$.

\iiind Hence $\CONC$ holds in both cases.

\iind This shows that $e \sim_{df_1,P} b \imp \CONC$.

\iind Hence $\CONC$ holds in both cases.

\ind This shows that $\angle dba \acute \imp \CONC$.

\ind Similarly $\angle dbc \acute \imp \CONC$.

\ind Thus $\CONC$ holds in both cases.

This proves the theorem. \qed }

\theorem 4.132. For any pointed cell $C$ in a plane $P$, with vertices
$b_0,\ldots b_{n-1}$,
$$ \forall i:\Z_n\ \forall a\from P\ (a \notin\ext_P C \imp
\exists j:\Z_n\sm\set i\ \seg{b_i}a \shortereq \seg{b_i}{b_j}). $$

\indentedlayout{

\proof

Consider any pointed cell $C$ in a plane $P$, with vertices $b_0,\ldots
b_{n-1}$.

\ind If $n=3$, theorem~4.130(ii) is the desired result.

\ind Suppose $n > 3$.

\iind Consider any $i:\Z_n$ and any point $a \from P$ such that $a \notin \ext_P
C$.

\iiind Abbreviate the desired conclusion $\exists j:\Z_n\sm\set i\ \seg{b_i}a
\shortereq \seg{b_i}{b_j}$ to $\CONC$.

\iiind By theorem~4.4(v) $b_i \apart a \OR \seg{b_i}a \shorter
\seg{b_i}{b_{i+1}}$.

\iiind Suppose $b_i \apart a$.

\iiiind Consider any $j:\closeopen{i+1,i-1}$.

\iiiiind This means $i \ne j,j+1$, so $b_i,b_j,b_{j+1}$ are contralinear,

\iiiiind so $b_ib_j \meets_{b_i} b_ib_{j+1}$,

\iiiiind so $a \out b_ib_j; b_ib_{j+1}$,

\iiiiind so $a \sim_{b_ib_j,P} b_{j+1} \OR a \simapart_{b_ib_j,P} b_{j+1} \OR
a \sim_{b_ib_{j+1},P} b_j \OR a \simapart_{b_ib_{j+1},P} b_j$.

\iiiiind Suppose $a \simapart_{b_ib_j,P} b_{j+1}$.

\iiiiiind Note that we cannot have $j = i+1$, since that would mean
$a \simapart_{b_ib_{i+1},P} b_{i+2}$, so $a \in \ext_P C$.

\iiiiiind Also $b_ib_{i+1} \meets_{b_i} b_ib_{j+1}$, so $a \out b_ib_{i+1} \OR a
\out b_ib_{j+1}$.

\iiiiiind Suppose $a \out b_ib_{i+1}$.

\iiiiiiind Since $a \notin \ext_P C$ we cannot have $a
\simapart_{b_ib_{i+1},P} b_j$,

\iiiiiiind so $a \sim_{b_ib_{i+1},P} b_j$.

\iiiiiiind But in any case $b_j \sim_{b_ib_{i+1},P} b_{j+1}$.

\iiiiiiind Thus by theorem~2.24(iv) $a \sim_{b_ib_{j+1},P} b_j$.

\iiiiiind This shows that $a \out b_ib_{i+1} \imp a \sim_{b_ib_{j+1},P} b_j$.

\iiiiiind Suppose $a \out b_ib_{j+1}$.

\iiiiiiind Then $a \sim_{b_ib_{j+1},P} b_j \OR a \simapart_{b_ib_{j+1},P} b_j$.

\iiiiiiind Suppose $a \simapart_{b_ib_{j+1},P} b_j$.

\iiiiiiiind Choose a point $b_{j+1}^*$ such that $\B(b_{j+1}^*,b_i,b_{j+1})$.

\iiiiiiiind Since $b_{j+1} \out b_ib_{i+1}$ theorem~2.17(viii) gives $b_{j+1}^*
\simapart_{b_ib_{i+1},P} b_{j+1}$.~(1)

\iiiiiiiind Similarly, since $b_{j+1} \out b_ib_j$ theorem~2.17(viii) gives
$b_{j+1}^* \simapart_{b_ib_j,P} b_{j+1} \simapart_{b_ib_j,P} a,b_{i+1}$.~(2)

\iiiiiiiind Also, $a \simapart_{b_ib_{j+1},P} b_j \sim_{b_ib_{j+1},P} b_{i+1}$,

\iiiiiiiind and so since $b_ib_{j+1} = b_ib_{j+1}^*$ we have
$a \simapart_{b_ib_{j+1}^*,P} b_{i+1}$.~(3)

\iiiiiiiind From (2) and (3) theorem~2.24(iv) gives $a \sim_{b_ib_{i+1},P}
b_{j+1}^*$

\iiiiiiiind Hence, using (1), $a \sim_{b_ib_{i+1},P} b_{j+1}^*
\simapart_{b_ib_{i+1},P} b_{j+1}$,

\iiiiiiiind so $a \in \ext_P C$,

\iiiiiiiind contrary to hypothesis.

\iiiiiiind This rules out the case $a \simapart_{b_ib_{j+1},P} b_j$.

\iiiiiiind Hence in fact $a \sim_{b_ib_{j+1},P} b_j$.

\iiiiiind This shows that $a \out b_ib_{j+1} \imp a \sim_{b_ib_{j+1},P} b_j$.

\iiiiiind Thus in both cases $a \sim_{b_ib_{j+1},P} b_j$.

\iiiiind This shows that $a \simapart_{b_ib_j,P} b_{j+1} \imp
a \sim_{b_ib_{j+1},P} b_j$.

\iiiiind Similarly (replacing $j,j+1,i+1 \rightarrow j+1,j,i-1$) we show $a
\simapart_{b_ib_{j+1},P} b_j \imp a \sim_{b_ib_j,P} b_{j+1}$.

\iiiiind Thus we can simplify the disjunction to $a \sim_{b_ib_j,P} b_{j+1} \OR
a \sim_{b_ib_{j+1},P} b_j$.

\iiiind This shows that $\forall j:\closeopen{i+1,i-1}\ (a \sim_{b_ib_j,P}
b_{j+1} \OR a \sim_{b_ib_{j+1},P} b_j)$.

\iiiind Abbreviate $a \sim_{b_ib_j,P} b_{j+1}$ to $U_j$, and $a
\sim_{b_ib_j,P} b_{j-1}$ to $D_j$.

\iiiind Then we have $\forall j:\closeopen{i+1,i-1}\ (U_j \OR D_{j+1})$.

\iiiind Now $b_ib_{i+1} \meets_{b_i} b_ib_{i-1}$, so $a \out b_ib_{i+1};
b_ib_{i-1}$.

\iiiind Suppose $a \out b_ib_{i+1}$.

\iiiiind Since $a \notin \ext_P C$ we cannot have $a \simapart_{b_ib_{i+1},P}
b_{i+2}$,

\iiiiind so $a \sim_{b_ib_{i+1},P} b_{i+2}$, i.e., $U_{i+1}$.

\iiiiind Hence by upward induction $\exists j:\closeopen{i+2,i-1}\ (U_{j-1} \and
D_{j+1}) \OR U_{i-2}$.

\iiiind This shows that $a \out b_ib_{i+1} \imp \exists j:\closeopen{i+2,i-1}\
(U_{j-1} \and D_{j+1}) \OR U_{i-2}$.

\iiiind Suppose $a \out b_ib_{i-1}$.

\iiiiind Since $a \notin \ext_P C$ we cannot have $a \simapart_{b_ib_{i-1},P}
b_{i-2}$,

\iiiiind so $a \sim_{b_ib_{i-1},P} b_{i-2}$, i.e., $D_{i-1}$.

\iiiiind Hence by downward induction $\exists j:\closeopen{i+2,i-1}\ (U_{j-1}
\and D_{j+1}) \OR D_{i+2}$.

\iiiind This shows that $a \out b_ib_{i-1} \imp \exists j:\closeopen{i+2,i-1}\
(U_{j-1} \and D_{j+1}) \OR D_{i+2}$.

\iiiind Thus in general $\exists j:\closeopen{i+2,i-1}\ (U_{j-1} \and
D_{j+1}) \OR U_{i-2} \OR D_{i+2}$.

\iiiind Suppose $\exists j:\closeopen{i+2,i-1}\ (U_{j-1} \and D_{j+1})$.

\iiiiind Choose such a $j$: hence $i \ne j-1,j,j+1$ and $a \sim_{b_ib_{j-1},P}
b_j$ and $a \sim_{b_ib_{j+1},P} b_j$.

\iiiiind Then by theorem~4.131 $\seg{b_i}a \shortereq \seg{b_i}{b_{j-1}};
\seg{b_i}{b_j}; \seg{b_i}{b_{j+1}}$,

\iiiiind so $\CONC$ holds.

\iiiind This shows that $\exists j:\closeopen{i+2,i-1}\ (U_{j-1} \and D_{j+1})
\imp \CONC$.

\iiiind Suppose $U_{i-2}$.

\iiiiind This means $a \sim_{b_ib_{i-2},P} b_{i-1}$.

\iiiiind Since $a \notin \ext_P C$ we also have $\NOT\, a
\simapart_{b_ib_{i-1},P} b_{i-2}$ and $\NOT\, a \simapart_{b_{i-1}b_{i-2},P}
b_i$.

\iiiiind So $a \notin \ext_P \tricell{b_i}{b_{i-1}}{b_{i-2}}$,

\iiiiind so by theorem~4.130(ii) $\seg{b_i}a \shortereq
\seg{b_i}{b_{i-1}};\seg{b_i}{b_{i-2}}$,

\iiiiind so $\CONC$ holds.

\iiiind This shows that $U_{i-2} \imp \CONC$.

\iiiind Similarly $D_{i+2} \imp \CONC$.

\iiiind Thus $\CONC$ holds in all three cases.

\iiind This shows that $b_i \apart a \imp \CONC$.

\iiind The other case, $\seg{b_i}a \shorter \seg{b_i}{b_{i+1}}$, immediately
implies $\CONC$.

\iiind Hence $\CONC$ holds in both cases.

\iind This shows that $\forall i:\Z_n\ \forall a \from P\ (a \notin \ext_P C
\imp \CONC)$.

\ind This shows that $\forall n>3\ \forall i:\Z_n\ \forall a\from P\ (a \notin
\ext_P C \imp \CONC)$.

\ind Hence $\forall i:\Z_n\ \forall a\from P\ (a \notin \ext_P C \imp \CONC)$
holds in general.

This proves the theorem. \qed }

\theorem 4.133. For any pointed cell $C$ in a plane $P$, with vertices
$b_0,\ldots b_{n-1}$,
$$ \forall^\# d,e\from P\ (d \in \int_P C \and e \notin \ext_P C \imp \exists
j:\Z_n\
\seg de \shortereq \seg d{b_j}). $$

\indentedlayout{

\proof

Consider any pointed cell $C$ in a plane $P$, with vertices $b_0,\ldots
b_{n-1}$, and any separate points $d,e\from P$ such that $d \in \int_P C$ and $e
\notin \ext_P C$.

\ind Abbreviate the desired conclusion $\exists j:\Z_n\ \seg de \shortereq \seg
d{b_j}$ to $\CONC$.

\ind By theorem~2.82(v) $d \apart b_0,\ldots b_{n-1}$.

\ind Consider any $j:\Z_n$.

\iind Since $d \in \int_P C$ we have $d \sim_{b_{j-1}b_j,P} b_{j+1}$ and $d
\sim_{b_jb_{j+1},P} b_{j-1}$,

\iind so by theorem~2.24(ii) $b_{j-1} \simapart_{db_j,P} b_{j+1}$.

\ind This shows that $\forall j:\Z_n\ b_{j-1} \simapart_{db_j,P} b_{j+1}$.

\ind For any $j:\Z_n$, abbreviate $e \sim_{db_j,P} b_{j-1}$ to $D_j$ and
$e \sim_{db_j,P} b_{j+1}$ to $U_j$.

\ind Consider any $i:\Z_n$.

\iind By the closest-point hypothesis (lsCPH) choose a point $e^*\from d{b_i}$
such that $e \apart e^* \imp e \out db_i$.

\iind Since $e \apart d$ we have $e \apart e^* \OR e^* \apart d$.

\iind Suppose $e \apart e^*$.

\iiind Then $e \out db_i$,

\iiind so by theorem~2.61(viii) $e \out \halfline d{b_i}$.

\iind This shows that $e \apart e^* \imp e \out \halfline d{b_i}$.

\iind Suppose $e^* \apart d$.

\iiind Then $e^* \sim_{d,db_i} b_i \OR e^* \simapart_{d,db_i} b_i$,

\iiind so $e^* \sim_d b_i \OR \B(e^*,d,b_i)$.

\iiind Suppose $e^* \sim_d b_i$.

\iiiind Since $d \in \int_P C$ we have $d \out b_{i-1}b_i$,

\iiiind so $b_i \out db_{i-1}$,

\iiiind so by theorem~2.23(vii) $e^* \sim_{db_{i-1},P} b_i$,

\iiiind so by theorem~2.18(ii) $e^* \apart e \OR e \sim_{db_{i-1},P} b_i$,

\iiiind so $e \out \halfline d{b_i} \OR U_{i-1}$.

\iiind This shows that $e^* \sim_d b_i \imp e \out \halfline d{b_i} \OR
U_{i-1}$.

\iiind Suppose $\B(e^*,d,b_i)$.

\iiiind Then by theorem~2.61(xi) $\halfline d{e^*} \apart \halfline d{b_i}$,

\iiiind so $e^* \out \halfline d{b_i}$,

\iiiind so by theorem~2.61(ii) $e^* \apart e \OR e \out \halfline d{b_i}$,

\iiiind so in both cases $e \out \halfline d{b_i}$.

\iiind This shows that $\B(e^*,d,b_i) \imp e \out \halfline d{b_i}$.

\iiind Thus, combining the two cases, $e \out \halfline d{b_i} \OR U_{i-1}$.

\iind This shows that $e^* \apart d \imp e \out \halfline d{b_i} \OR U_{i-1}$.

\iind Combining the two cases gives $e \out \halfline d{b_i} \OR U_{i-1}$.

\ind This shows that $\forall i:\Z_n\ (e \out \halfline d{b_i} \OR
U_{i-1})$.~(1)

\ind Similarly $\forall i:\Z_n\ (e \out \halfline d{b_i} \OR D_{i+1})$.~($1'$)

\ind Consider any $j:\Z_n$ such that $e \out \halfline d{b_j}$.

\iind By the closest-point hypothesis (lsCPH) choose a point $e^*\from d{b_j}$
such that $e \apart e^* \imp e \out db_j$.

\iind Since $e \apart d$ we have $e \apart e^* \OR e^* \apart d$.

\iind Suppose $e \apart e^*$.

\iiind Then $e \out db_j$,

\iiind so $D_j \OR U_j$.

\iind This shows that $e \apart e^* \imp D_j \OR U_j$.

\iind Suppose $e^* \apart d$.

\iiind Then $e^* \sim_{d,db_j} b_j \OR e^* \simapart_{d,db_j} b_j$,

\iiind so $e^* \sim_d b_j \OR \B(e^*,d,b_j)$.

\iiind Suppose $e^* \sim_d b_j$.

\iiiind Then by theorem~2.61(x) $\halfline d{e^*} = \halfline d{b_j}$,

\iiiind so $e^* \in \halfline d{b_j}$,

\iiiind whereas $e \out \halfline d{b_j}$, so $e \apart e^*$,

\iiiind so $D_j \OR U_j$.

\iiind This shows that $e^* \sim_d b_{i-1} \imp D_j \OR U_j$.

\iiind Suppose $\B(e^*,d,b_j)$.

\iiiind Since $d \in \int_P C$ we have $d \out b_{j-1}b_j$, so
$b_j \out db_{j-1}$,

\iiiind so by theorem~2.17(viii) $e^* \simapart_{db_{j-1},P} b_j$,

\iiiind so by theorem~2.19(i) $e^* \apart e \OR e \simapart_{db_{j-1},P} b_j$,

\iiiind but $e \simapart_{db_{j-1},P} b_j \imp e \simapart_{db_{j-1},P} b_j
\simapart_{db_{j-1},P} b_{j-2} \imp D_{j-1}$,

\iiiind so we obtain $D_j \OR U_j \OR D_{j-1}$.

\iiind This shows that $\B(e^*,d,b_j) \imp D_j \OR U_j \OR D_{j-1}$.

\iiind Combining the two cases gives $D_j \OR U_j \OR D_{j-1}$.

\iind This shows that $e^* \apart d \imp D_j \OR U_j \OR D_{j-1}$.

\iind Combining the two cases gives $D_j \OR U_j \OR D_{j-1}$.

\ind This shows that $\forall j:\Z_n\ (e \out \halfline d{b_j} \imp
D_j \OR U_j \OR D_{j-1})$.~(2)

\ind Consider any unequal $i,j:\Z_n$.

\iind By the closest-point hypothesis (lsCPH) choose a point $d^* \from
b_ib_j$ such that $d \apart d^* \imp d \out b_ib_j$.

\iind Since $d \in \int_P C$ theorem~2.72(iv) gives $d \apart d^* \OR d^* \in
\int_P C$.

\iind Suppose $d \apart d^*$.

\iiind Then $d \out b_ib_j$,

\iiind so $b_i \out db_j$,

\iiind so $db_i \apart db_j$,

\iiind so by theorem~2.61(ix) $\halfline d{b_i} \apart \halfline d{b_j}$.

\iind This shows that $d \apart d^* \imp \halfline d{b_i} \apart \halfline
d{b_j}$.

\iind Suppose $d^* \in \int_P C$.

\iiind Now, $i-1 \ne j \OR j \ne i+1$,

\iiind so $d^* \sim_{b_ib_{i-1},P} b_j \OR d^* \sim_{b_ib_{i+1},P} b_j$,
respectively,

\iiind so in both cases theorem~2.23(vi) gives $d^* \sim_{b_i} b_j$.

\iiind Similarly $d^* \sim_{b_j} b_i$.

\iiind Hence by theorem~2.23(x) $\B(b_i,d^*,b_j)$,

\iiind so by theorem~2.61(xi) $\halfline{d^*}{b_i} \apart \halfline{d^*}{b_j}$,

\iiind so $b_i \out \halfline{d^*}{b_j}$,

\iiind so by theorem~2.61(iv) $d^* \apart d \OR b_i \out \halfline d{b_j}$,

\iiind and in both cases $\halfline d{b_i} \apart \halfline d{b_j}$.

\iind This shows that $d^* \in \int_P C \imp \halfline d{b_i} \apart \halfline
d{b_j}$.

\iind Thus in both cases $\halfline d{b_i} \apart \halfline d{b_j}$.

\ind This shows that $\forall^{\ne} i,j:\Z_n\ \halfline d{b_i} \apart
\halfline d{b_j}$,

\ind i.e., $\apart\!(\halfline d{b_0}, \ldots \halfline d{b_{n-1}})$.

\ind Hence, by theorem~2.61(i) and theorem~0.3, $\exists i:\Z_n\ \forall
j\ne i\ \halfline de \apart \halfline d{b_j}$.

\ind Choose such an $i$.

\ind Then $\forall j\ne i\ e \out \halfline d{b_j}$.

\ind Moreover, by (1) and ($1'$), $e \out \halfline d{b_i} \OR (U_{i-1} \and
D_{i+1})$.

\ind Suppose $e \out \halfline d{b_i}$.

\iind Thus $\forall j:\Z_n\ e \out \halfline d{b_j}$.

\iind By (2), $D_1 \OR U_1 \OR D_0$.

\iind Consider any $j:\Z_n$ such that $U_j$ holds.

\iiind We have $e \out \halfline d{b_{j+1}}$ and $\NOT\, D_j$, so by (2)
$U_{j+1} \OR D_{j+1}$.

\iiind Suppose $D_{j+1}$.

\iiiind Thus we have $e \sim_{db_{j+1},P} b_j$ and $e \sim_{db_j,P} b_{j+1}$,

\iiiind so $b_{j+1} \out db_j$, i.e., $d,b_j,b_{j+1}$ are contralinear,

\iiiind and, since $d \in \int_P C$ and $e \notin \ext_P C$, also
$\NOT\, e \simapart_{b_jb_{j+1},P} d$,

\iiiind so $e \notin \ext_P \tricell d{b_j}{b_{j+1}}$,

\iiiind so by theorem~4.130(ii) $\seg de \shortereq \seg d{b_j}; \seg
d{b_{j+1}}$,

\iiiind so $\CONC$ holds.

\iiind This shows that $D_{j+1} \imp \CONC$.

\iiind Combining the two cases gives $U_{j+1} \OR \CONC$.

\iind This shows that $\forall j:\Z_n\ (U_j \imp U_{j+1} \OR \CONC)$.

\iind Hence by induction $U_1 \imp \forall j:\Z_n\ U_j \OR \CONC$.

\iind Suppose $\forall j:\Z_n\ U_j$.

\iiind Consider any $j:\Z_n$.

\iiiind Thus $e \sim_{db_j,P} b_{j+1}$ and $e \sim_{db_{j+1},P} b_{j+2}
\simapart_{db_{j+1},P} b_j$,

\iiiind so by theorem~2.24(ii) $b_j \sim_{de,P} b_{j+1}$.

\iiind This shows that $\forall j:\Z_n\ b_j \sim_{de,P} b_{j+1}$,

\iiind i.e., $\forall j:\Z_n\ b_j \sim_{de,P} b_0$,

\iiind i.e., $\forall j:\Z_n\ b_j \in \int_P X$, where $X$ is the
halfplane $(de,b_0)$,

\iiind so by theorem~2.106(iii) $d \in \int_P\, (X) \OR d \in \ext_P C$.

\iiind But both disjuncts are impossible.

\iind This refutes $\forall j:\Z_n\ U_j$.

\iind Hence in fact $U_1 \imp \CONC$.

\iind Similarly we show $\forall j:\Z_n\ (D_j \imp D_{j-1} \OR \CONC)$,

\iind so by induction $D_1 \OR D_0 \imp \forall j:\Z_n\ D_j \OR \CONC$.

\iind But we can similarly refute $\forall j:\Z_n\ D_j$,

\iind so in fact $D_1 \OR D_0 \imp \CONC$.

\iind Thus $\CONC$ holds in all three cases.

\ind This shows that $e \out \halfline d{b_i} \imp \CONC$.

\ind Suppose $U_{i-1}$ and $D_{i+1}$.

\iind Then $\NOT\, e \simapart_{db_{i-1},P} b_i$ and $\NOT\, e
\simapart_{db_{i+1},P} b_i$.

\iind Since $d \in \int_P C$ and $e \notin \ext_P C$, we also have
$b_{i-1} \sim_{b_ib_{i+1},P} d$ and $b_{i+1} \sim_{b_{i-1}b_i,P} d$ and $\NOT\,
e \simapart_{b_{i-1}b_i,P} d$ and $\NOT\, e \simapart_{b_ib_{i+1},P} d$.

\iind Thus by theorem~4.131 $\seg de \shorter \seg d{b_{i-1}};\seg d{b_i};\seg
d{b_{i+1}}$,

\iind so $\CONC$ holds.

\ind This shows that $U_{i-1} \and D_{i+1} \imp \CONC$.

\ind Thus $\CONC$ holds in both cases.

This proves the theorem. \qed }

\theorem 4.134. For any planes $P,P'$, and any polygons $U,V$ in $P$ and $U'$
in $P'$, such that $V \finer U \cong U'$, there exists a polygon $V'$ in $P'$
such that

\item{(i)} $V \cong V' \finer U'$,

\item{(ii)} $\disc(U) \and U=V \imp U'=V'$,

\item{(iii)} $\disc(U') \and V \subset U \imp V' \subset U'$,

\item{(iv)} $\disc(V) \and \disc(U') \imp \disc(V')$.

\medskip\f
(I shall call $V'$ the \i{induced} polygon.)

\indentedlayout{

\proof

Consider any planes $P,P'$ and any polygons $U\equiv(C_1,\ldots C_m)$ and
$V\equiv(D_1,\ldots D_n)$ in $P$ and $U'\equiv(C'_1,\ldots C'_m)$ in $P'$, such
that $V \finer U \cong U'$.

\ind For each $i:\set{1,\ldots m}$, choose contralinear $a_i,b_i,c_i\from P$ and
contralinear $a'_i,b'_i,c'_i\from P'$ such that $\triangle{a_i}{b_i}{c_i} \cong
\triangle{a'_i}{b'_i}{c'_i}$ and $T_{a_ib_ic_i}^{a'_ib'_ic'_i}(C_i,C'_i)$, and
define $T_i \equiv T_{a_ib_ic_i}^{a'_ib'_ic'_i}$.

\ind For each $j:\set{1,\ldots n}$,

\iind choose $i:\set{1,\ldots m}$ such that $D_j \subseteq C_i$,

\iind and choose the cell $D'_j$ in $P'$ such that $T_i(D_j,D'_j)$,

\iind giving $D_j \cong D'_j$ and, by theorem~4.117(x), $D'_j \subseteq C'_i$.

\ind This gives cells $D'_1,\ldots D'_n$ such that $\forall j\ \exists i\
(T_i(D_j,D'_j) \and D_j \subseteq C_i \and D'_j \subseteq C'_i)$.

\ind Choose the polygon $V'\equiv (D'_1,\ldots D'_n)$.

\smallbreak

\ind (i) This gives $V \cong V' \finer U'$.

\smallbreak

\ind (ii)

\ind Suppose $\disc(U)$ and $U=V$.

\iind Part~(i) gives $V' \finer U'$, so by theorem~2.90(ii) $V' \subseteq
U'$.

\iind Consider any point $d' \from \int_{P'} U'$.

\iiind Choose $i:\set{1,\ldots m}$ such that $d' \in \int_{P'} C'_i$.

\iiind We have $d' \in P'$, so by theorem~4.87(iii,v) choose the point
$d \from P$ such that $T_i(d,d')$.

\iiind By theorem~4.117(vi) $d \in \int_P C_i$, so $d \in \int_P U$.

\iiind Consider any cell $C'$ in $P'$ such that $d' \in \int_{P'} C'$.

\iiiind By theorem~4.117(ii) choose the cell $C$ such that $T_i(C,C')$.

\iiiind By theorem~4.117(vi) $d \in \int_P C$,

\iiiind so $d \in \int_P\, C \cap C_i$.

\iiiind Since $U \subseteq V$ choose a point $e\from\int_P\, C \cap C_i$ such
that $e \in \int_P V$.

\iiiind Choose $j:\set{1,\ldots n}$ such that $e \in \int_P D_j$.

\iiiind Choose the $k:\set{1,\ldots m}$ in the definition of $D'_j$ such that
$T_k(D_j,D'_j)$ and $D_j \subseteq C_k$.

\iiiind Then $e \in \int_P C_k$;

\iiiind but we also have $e \in \int_P C_i$;

\iiiind so since $\disc(U)$ we must have $i=k$.

\iiiind Thus $T_i(D_j,D'_j)$.

\iiiind By theorem~4.87(v) choose the point $e'\from P'$ such that $T_i(e,e')$.

\iiiind Now, $e \in \int_P C$, so by theorem~4.117(vi) $e' \in \int_{P'} C'$
and $e' \in \int_{P'} D'_j$,

\iiiind so $e' \in \int_{P'} V'$.

\iiiind Thus $\exists e'\from \int_{P'} C'\ e' \in \int_{P'} V'$.

\iiind This shows that $\forall C':\cell(P')\ (d' \in \int_{P'} C'
\imp \exists e'\from \int_{P'} C'\ e' \in \int_{P'} V')$.

\iind This shows that $\forall d'\from\int_{P'} U'\
\forall C':\cell(P')\ (d' \in \int_{P'} C'
\imp \exists e'\from \int_{P'} C'\ e' \in \int_{P'} V')$,

\iind i.e., $U' \subseteq V'$.

\iind Thus $U' = V'$.

\ind This shows that $\disc(U) \and U=V \imp U'=V'$.

\medbreak

\ind (iii)

\ind The cells $D_1',\ldots D'_n$ have construction lines $l_1,\ldots l_N$.

\ind Suppose $\disc(U')$ and $V \subset U$.

\iind Then $V \subsetll U$, so choose a point $a$ such that $a \in \ext_P V$
and $a \in \int_P U$.

\iind Choose $i:\set{1,\ldots m}$ such that $a \in \int_P C_i$.

\iind By theorem~2.85(xi) choose a cell $E$ in $P$ such that $a \in \int_P E$
and $\forall b\from\int_P E\ b \in \ext_P V$.

\iind By theorem~4.117(ii) choose the cell $E'$ in $P'$ such that $T_i(E,E')$.

\iind By theorem~4.87(v) choose the point $a' \from P'$ such that $T_i(a,a')$.

\iind Then by theorem~4.117(vi) $a' \in \int_{P'} C'_i$ and $a' \in \int_{P'}
E'$,

\iind so $a' \in \int_{P'} C'_i \cap E'$,

\iind so by theorem~2.72(xv) choose a point $b' \from \int_{P'} C'_i \cap E'$
such that $b' \out l_1,\ldots l_N$.

\iind Then $b' \in \int_{P'} C'_i$ and $b' \in \int_{P'} E'$, so $b' \in
\int_{P'} U'$.

\iind By theorem~4.87(iii,v) choose the point $b\from P$ such that $T_i(b,b')$.

\iind By theorem~4.117(vi) $b \in \int_P C_i$ and $b \in \int_P E$,
so $b \in \ext_P V$.

\iind Consider any $j:\set{1,\ldots n}$.

\iiind Choose the $k:\set{1,\ldots m}$ in the definition of $D'_j$ such
that $T_k(D_j,D'_j)$ and $D_j \subseteq C_k$.

\iiind Suppose $i=k$.

\iiiind Then $T_i(D_j,D'_j)$.

\iiiind Since $b \in \ext_P V$ we have $b \in \ext_P D_j$,

\iiiind so by theorem~4.117(vii) $b' \in \ext_{P'} D'_j$.

\iiind This shows that $i=k \imp b' \in \ext_{P'} D'_j$.

\iiind Suppose $i \ne k$.

\iiiind Then $\disj(C'_i,C'_k)$,

\iiiind so $b' \notin \int_{P'} C'_k$,

\iiiind Since $D_j \subseteq C_k$ theorem~4.117(x) gives $D'_j \subseteq C'_k$,

\iiiind so $b' \notin \int_{P'} D'_j$.

\iiiind But by theorem~2.72(viii) $b' \in \int_{P'} D'_j \OR b' \in \ext_{P'}
D'_j$,

\iiiind so in fact $b' \in \ext_{P'} D'_j$.

\iiind This shows that $i \ne k \imp b' \in \ext_{P'} D'_j$.

\iiind Thus in either case $b' \in \ext_{P'} D'_j$.

\iind This shows that $\bigwedge_{j=1}^n b' \in \ext_{P'} D'_j$,

\iind so $b' \in \ext_{P'} V'$.

\iind Thus $V' \subsetll U'$.

\iind Theorem~2.90(ii) gives $V' \subseteq U'$.

\iind So $V' \subset U'$.

\ind This shows that $\disc(U') \and V \subset U \imp V' \subset U'$.

\medbreak

\ind (iv)

\ind Suppose $\disc(V)$ and $\disc(U')$.

\iind Consider any unequal $j,l:\set{1,\ldots n}$.

\iiind Choose the $i:\set{1,\ldots n}$ in the definition of $D'_j$ such that
$T_i(D_j,D'_j)$ and $D_j \subseteq C_i$ and $D'_j \subseteq C'_i$,

\iiind and similarly choose the $k:\set{1,\ldots n}$ in the definition of
$D'_l$ such that $T_k(D_l,D'_l)$ and $D_l \subseteq C_k$ and $D'_l \subseteq
C'_k$.

\iiind Suppose $i = k$.

\iiiind Since $\disc(V)$ we have $\disj(D_j,D_l)$,

\iiiind so, since $T_i(D_j,D'_j)$, and $T_i(D_l,D'_l)$, theorem~4.117(xiii)
gives $\disj(D'_j,D'_l)$.

\iiind This shows that $i = k \imp \disj(D'_j,D'_l)$.

\iiind Suppose $i \ne k$.

\iiiind Since $\disc(U')$ we have $\disj(C'_i,C'_k)$,

\iiiind so, since $D'_j \subseteq C'_i$ and $D'_l \subseteq C'_k$,
theorem~2.88(ii) gives $\disj(D'_j,D'_l)$.

\iiind This shows that $i \ne k \imp \disj(D'_j,D'_l)$.

\iiind Thus in both cases $\disj(D'_j,D'_l)$.

\iind This shows that $\forall j,l:\set{1,\ldots n}\ (j \ne l \imp
\disj(D'_j,D'_l))$,

\iind i.e., $\disc(V')$.

\ind This shows that $\disc(V) \and \disc(U') \imp \disc(V')$.

This proves the theorem. \qed }

\theorem 4.135. For any planes $P,P'$, and any polygons $U$ in $P$ and $U',W'$
in $P'$ such that $U \cong U' \subset W'$ and $U$ is outhabited, there exist
polygons $V$ in $P$ and $V'$ in $P'$ such that

\item{(i)} $U \subset V \cong V' \subset W'$,

\item{(ii)} $\disc(U) \imp \disc(V)$,

\item{(iii)} $\disc(U') \imp \disc(V')$.

\indentedlayout{

\proof

Consider any such planes $P,P'$ and polygons $U$, $U'$ and $W' \equiv
(E'_1,\ldots E'_r)$.

\ind Choose a point $a\in\ext_P U$.

\ind Choose a point $a'$ such that $a' \in \ext_{P'} U'$ and $a' \in \int_{P'}
W'$.

\ind By theorem~1.10(ii) choose a point $b\from P$ such that $a \apart b$ and a
point $d' \from P'$ such that $a' \apart d'$.

\ind By axiom~4.2 choose a point $b'\from P'$ such that $\B(d',a',b')$ and
$\seg ab \cong \seg{a'}{b'}$.

\ind By theorem~1.4(ii) choose a point $c\from P$ such that $c \out ab$ and
choose a point $e' \from P'$ such that $e' \out a'b'$ (giving $P' = a'b'e'$).

\ind By theorem~4.15(iii) choose the point $c'$ such that $c'
\simapart_{a'b',P'} e'$ and $\C ac$ and $\C bc$.

\ind Thus $\triangle abc \cong \triangle{a'}{b'}{c'}$.

\ind Define $T \equiv T_{abc}^{a'b'c'}$.

\ind Since $a \in \ext_P U$, by theorem~2.85(xi) choose a cell $C$ in $P$ such
that $a \in \int_P C$ and $\forall b\from\int_P C\ b \in \ext_P U$.

\ind By theorem 4.117(ii) choose the cell $C'$ in $P'$ such that $T(C,C')$.

\ind Since $T(a,a')$ theorem~4.117(vi) gives $a' \in \int_{P'} C'$.

\ind Since $a' \in \ext_{P'} U'$, by theorem~2.85(xi) choose a cell $D'$ in $P'$
such that $a' \in \int_{P'} D'$ and $\forall d'\from\int_{P'} D'\ d' \in
\ext_{P'} U'$.

\ind Since $a' \in \int_{P'} W'$ choose $k:\set{1,\ldots r}$ such that $a' \in
\int_{P'} E'_k$.

\ind Then $a' \in \int_{P'} C' \cap D' \cap E'_k$,

\ind so by theorem~2.74 choose a cell $E'$ in $P'$ such that $a' \in
\int_{P'} E'$ and $E' \subset C' \cap D' \cap E'_k$.

\ind By theorem 4.117(ii) choose the cell $E$ in $P$ such that $T(E,E')$.

\ind By theorem~4.117(vi) $a \in \int_P E$.

\ind Also $E' \subset C' \cap D' \cap E'_k \subseteq C'$, so by theorem~4.117(x)
$E \subseteq C$.

\ind Define a polygon $V \equiv U \cup (E)$ in $P$ and a polygon $V' \equiv U'
\cup (E')$ in $P'$.

\medbreak

\ind (i)

\ind Now $a \in \int_P (E)$, so $a \in \int_P V$.

\ind But $a \in \ext_P U$, so $U \subsetll V$.

\ind By theorem~2.87(iii) $U \subseteq V$,

\ind so $U \subset V$.

\ind We have $E \cong E'$ and $U \cong U'$, so $V \cong V'$.

\ind For any point $f'\from\int_{P'} (E')$, we have $f' \in\int_{P'} E'$, so
$f' \in \int_{P'} E'_k$, so $f' \in \int_{P'} W'$;

\ind thus by theorem~2.85(vii) $(E') \subseteq W'$.

\ind Hence by theorem~2.87(iv) $V' \equiv U' \cup (E') \subseteq W'$.

\ind Since $E' \subset C' \cap D' \cap E'_k$ choose a point $d'$ such that $d'
\in \ext_{P'} E'$ and $d' \in \int_{P'} C' \cap D' \cap E'_k$.

\ind Then $d' \in \int_{P'} D'$, so $d' \in \ext_{P'} U'$, so $d' \in
\ext_{P'} V'$;

\ind also $d' \in \int_{P'} E'_k$, so $d' \in \int_{P'} W'$.

\ind Thus $V' \subsetll W'$,

\ind so $V' \subset W'$.

\ind In conclusion $U \subset V \cong V' \subset W'$.

\medbreak

\ind (ii)

\ind It is vacuously true that $\disc((E))$.

\ind Consider any point $d$ such that $d \in \int_P U$ and $d \in \int_P
(E)$.

\iind Then $d \in \int_P E$, so $d \in \int_P C$, so $d \in \ext_P U$,

\iind which is a contradiction.

\ind This shows that $\disj(U,(E))$.

\ind Thus by theorem~2.88(v) $\disc(U) \imp \disc(V)$.

\medbreak

\ind (iii)

\ind It is vacuously true that $\disc((E'))$.

\ind Consider any point $f'$ such that $f' \in \int_{P'} U'$ and $f' \in
\int_{P'} (E')$.

\iind Then $f' \in \int_{P'} E'$, so $f' \in \int_{P'}C' \cap D' \cap E'_k$, so
$f' \in \int_{P'} D'$, so $f' \in \ext_{P'} U'$,

\iind which is a contradiction.

\ind This shows that $\disj(U',(E'))$.

\ind Thus by theorem~2.88(v) $\disc(U') \imp \disc(V')$.

This proves the theorem. \qed }

\defn Define three relations between polygons in a plane $P$, $U \lessarea V$
or $V \morearea U$ ($U$ has less area than $V$), $U \lesseqarea V$ or $V
\moreeqarea U$ ($U$ has no more area than $V$) and $U \samearea V$ ($U$ has the
same area as $V$), by
$$\eqalign{
U \lessarea V &\iff \exists W_1,W_2:\poly(P)\
(\disc(W_1) \and \disc(W_2) \and U = W_1 \and W_1 \cong W_2 \and W_2
\subset V) \cr
U \lesseqarea V &\iff \exists W_1,W_2:\poly(P)\
(\disc(W_1) \and \disc(W_2) \and U = W_1 \and W_1 \cong W_2 \and W_2
\subseteq V) \cr
U \samearea V &\iff \exists W_1,W_2:\poly(P)\ (\disc(W_1) \and
\disc(W_2) \and U = W_1 \and W_1 \cong W_2 \and W_2 = V).
}\kern-2pt$$
(\ic{$U \samearea V$} may be read as \ic{$U$ can be decomposed into disjoint
cells, which can be moved around separately and reassembled to give $V$}. This
is our first attempt to define a concept of area comparison for polygons. It
comes from Hilbert [11, \S18]. It will need extending later.)

\theorem 4.136. For any plane $P$,

\item{(i)} the relations $\lessarea$, $\lesseqarea$ and $\samearea$ respect
equality

\item{(ii)} $\forall U,V\ (U \samearea V \imp U \lesseqarea V)$

\item{(iii)} $\forall U,V\ (U \lessarea V \imp U \lesseqarea V)$

\item{(iv)} the relations $\lesseqarea$ and $\samearea$ are reflexive on
polygons in $P$

\item{(v)} the relation $\samearea$ is symmetric on polygons in $P$

\item{(vi)} the relations $\lessarea$, $\lesseqarea$ and $\samearea$ are
transitive on polygons in $P$

\item{(vii)} $\forall U,V,W:\poly(P)\ (U \lessarea V \and V \lesseqarea W \imp U
\lessarea W)$

\item{(viii)} $\forall U,V,W:\poly(P)\ (U \lesseqarea V \and
V \lessarea W \imp U \lessarea W)$

\item{(ix)} $\forall U,U':\poly(P)\ (\exists^\text{cl} a,b,c\from P\
\exists^\text{cl} a',b',c'\from P\ (\triangle abc \cong \triangle{a'}{b'}{c'}
\and T_{abc}^{a'b'c'}(U,U')) \imp U \samearea U')$

\item{(x)} $\forall C,D:\cell(P)\ (C \cong D \imp (C) \samearea (D))$

\item{(xi)} $\forall U,V:\poly(P)\ (\disc(U) \and \disc(V) \and U \cong V \imp
U \samearea V)$

\item{(xii)} $\forall U,V:\poly(P)\ (\disc(V) \and U \cong V \imp
U \lesseqarea V)$

\item{(xiii)} $\forall U,V:\poly(P)\ (U \subseteq V \imp U \lesseqarea V)$

\item{(xiv)} $\forall U,V:\poly(P)\ (U \subset V \imp U \lessarea V)$

\item{(xv)} $\forall U,U',V,V':\poly(P)\ (U \lessarea U' \and V \lesseqarea V'
\and \disj(U',V') \imp U \cup V \lessarea U' \cup V')$

\item{(xvi)} $\forall U,U',V,V':\poly(P)\ (U \lesseqarea U' \and
V \lesseqarea V' \and \disj(U',V') \imp U \cup V \lesseqarea U' \cup V')$

\item{(xvii)} $\forall U,U',V,V':\poly(P)\ (U \samearea U' \and V \samearea V'
\and \disj(U,V) \and \disj(U',V') \imp U \cup V \samearea U' \cup V')$.

\indentedlayout{

\proof

Consider any plane $P$.

\ind (i,ii,iii) are immediate from the definitions.

\medbreak

\ind (iv)

\ind Consider any polygons $U,V$ in $P$ such that $U = V$.

\iind By theorem~2.110(i) choose a discrete polygon $W$ such that $U = W$.

\iind Then $U = W \cong W = V$,

\iind so $U \samearea V$.

\ind This shows that $\forall U,V:\poly(P)\ (U = V \imp U \samearea V)$.

\ind Hence by part~(ii) $\forall U,V:\poly(P)\ (U = V \imp U \lesseqarea V)$.

\medbreak

\ind (v) is immediate.

\medbreak

\ind (vi)

\ind Consider any polygons $U,V,W$ in $P$ such that $U \lessarea V$ and $V
\lessarea W$.

\iind Choose discrete polygons $W_1,W_2,W_3,W_4$ such that $U = W_1$ and $W_1
\cong W_2$ and $W_2 \subset V$ and $V = W_3$ and $W_3 \cong W_4$ and $W_4
\subset W$.

\iind Then $W_2 \subset V = W_3$, so by theorem~2.89(iv) $W_2 = W_2 \cap W_3$.

\iind By theorem~2.90(vi), $W_2 \coarser W_2 \cap W_3 \finer W_3$.

\iind By theorem~2.89(vii), $\disc(W_2\cap W_3)$.

\iind Since $W_2 \cap W_3 \finer W_2 \cong W_1$ use theorem~4.134(i,ii,iv)
to construct the induced polygon $W'_2$ in $P$ such that $W_2 \cap W_3 \cong
W'_2 \finer W_1$ and $W_1 = W'_2$ and $\disc(W'_2)$.

\iind Since $W_2 \cap W_3 \finer W_3 \cong W_4$ use theorem~4.134(i,iv) to
construct the induced polygon $W'_3$ in $P$ such that $W_2 \cap W_3 \cong W'_3
\finer W_4$ and $\disc(W'_3)$.

\iind Then by theorem~2.90(ii) $W'_3 \subseteq W_4$.

\iind Thus $U = W_1 = W'_2$ and $W'_2 \cong W_2 \cap W_3 \cong W_3'$ and
$W_3' \subseteq W_4 \subset W$,

\iind so $U \lessarea W$.

\ind This shows that $\forall U,V,W:\poly(P)\ (U \lessarea V \and V \lessarea W
\imp U \lessarea W)$.

\ind The proofs of $\forall U,V,W:\poly(P)\ (U \lesseqarea V \and V
\lesseqarea W \imp U \lesseqarea W)$ and
$\forall U,V,W:\poly(P)\ (U \samearea V \and V \samearea W \imp U \samearea W)$
are almost identical, with some $\subset$ relations replaced by $\subseteq$ and
$=$ respectively.

\medbreak

\ind (vii,viii) are almost identical to (vi), with some $\subset$ relations
replaced by $\subseteq$.

\medbreak

\ind (ix)

\ind Consider any polygons $U,U'$ in $P$.

\iind Suppose there exist contralinear points $a,b,c$ and contralinear points
$a',b',c'$ in $P$ such that $\triangle abc \cong \triangle{a'}{b'}{c'}$ and
$T_{abc}^{a'b'c'}(U,U')$

\iiind Choose such points $a,b,c,a',b',c'$.

\iiind By theorem~2.110(i) choose a discrete polygon $V$ in $P$ such that
$U=V$.

\iiind By theorem~4.117(iii) choose the polygon $V'$ in $P$ such that
$T_{abc}^{a'b'c'}(V,V')$.

\iiind Then $V \cong V'$,

\iiind and by theorem~4.117(xv,xi) $\disc(V')$ and $U'=V'$.

\iiind Since $U = V \cong V' = U'$ this gives $U \samearea U'$.

\iind This shows that $\exists^\text{cl} a,b,c\from P\
\exists^\text{cl} a',b',c'\from P\ (\triangle abc \cong \triangle{a'}{b'}{c'}
\and T_{abc}^{a'b'c'}(U,U')) \imp U \samearea U'$.

\ind This shows that $\forall U,U':\poly(P)\ (\exists^\text{cl} a,b,c\from P\
\exists^\text{cl} a',b',c'\from P\ ({\triangle abc \cong \triangle{a'}{b'}{c'}}
\and T_{abc}^{a'b'c'}(U,U')) \imp U \samearea U')$.

\medbreak

\ind (x)

\ind Consider any cells $C,D$ in $P$ such that $C \cong D$.

\iind Choose polygons $W_1 \equiv (C)$ and $W_2 \equiv (D)$.

\iind It is immediate that $W_1$ and $W_2$ are discrete and $(C) \cong (D)$.

\iind Thus $(C) \samearea (D)$.

\ind This shows that $\forall C,D:\cell(P)\ (C \cong D \imp (C) \samearea
(D))$.

\medbreak

\ind (xi) is immediate (taking $W_1 \equiv U$ and $W_2 \equiv V$).

\medbreak

\ind (xii)

\ind Consider any polygons $U,V$ in $P$ such that $\disc(V)$ and $U \cong V$.

\iind By theorem~2.110(i) choose a discrete polygon $U^*$ in $P$ such that
$U^* \finer U$ and $U = U^*$.

\iind Since $U^* \finer U \cong V$ use theorem~4.134(i,iv) to construct the
induced polygon $V'$ such that $U^* \cong V' \finer V$ and $\disc(V')$.

\iind By theorem~2.90(ii) $V' \subseteq V$.

\iind Thus we have $U = U^* \cong V' \subseteq V$,

\iind so $U \lesseqarea V$.

\ind This shows that $\forall U,V:\poly(P)\ (\disc(V) \and U \cong V \imp
U \lesseqarea V)$.

\medbreak

\ind (xiii)

\ind Consider any polygons $U,V$ in $P$ such that $U \subseteq V$.

\iind By theorem~2.110(i) choose a discrete polygon $W$ in $P$ such that $U
= W$.

\iind By theorem~4.120(iv) $W \cong W$.

\iind Thus $U = W \cong W = U \subseteq V$,

\iind so $U \lesseqarea V$.

\ind This shows that $\forall U,V:\poly(P)\ (U \subseteq V \imp U \lesseqarea
V)$.

\medbreak

\ind (xiv)

\ind Consider any polygons $U,V$ in $P$ such that $U \subset V$.

\iind By theorem~2.110(i) choose a discrete polygon $W$ in $P$ such that $U =
W$.

\iind By theorem~4.120(iv) $W \cong W$.

\iind Thus $U = W \cong W = U \subset V$,

\iind so $U \lessarea V$.

\ind This shows that $\forall U,V:\poly(P)\ (U \subset V \imp U \lessarea V)$.

\medbreak

\ind (xv)

\ind Consider any polygons $U,U',V,V'$ in $P$ such that $U \lessarea U'$ and
$V \lesseqarea V'$ and $\disj(U',V')$.

\iind Choose discrete polygons $W_1,W_2$ in $P$ such that $U = W_1 \cong W_2
\subset U'$.

\iind Choose discrete polygons $W_3,W_4$ in $P$ such that $V = W_3 \cong W_4
\subseteq V'$.

\iind Since $\disj(U',V')$ theorem~2.88(ii) gives $\disj(U',W_4)$ and
$\disj(W_2,W_4)$,

\iind so by theorem~2.88(viii) $W_2 \cup W_4 \subset U' \cup V'$,

\iind and by theorem~2.88(v) $\disc(W_2 \cup W_4)$.

\iind By theorem~4.120(vii), $W_1 \cup W_3 \cong W_2 \cup W_4$.

\iind By theorem~2.110(i) choose a discrete polygon $W'$ in $P$ such that
$W' \finer W_1 \cup W_3$ and $W_1 \cup W_3 = W'$.

\iind Since $W' \finer W_1 \cup W_3 \cong W_2 \cup W_4$ use theorem~4.134(i,iv)
to construct the induced polygon $W''$ such that $W' \cong W'' \finer W_2 \cup
W_4$ and $\disc(W'')$.

\iind Then by theorem~2.90(ii) $W'' \subseteq W_2 \cup W_4$.

\iind Thus $U \cup V = W_1 \cup W_3 = W' \cong W'' \subseteq W_2 \cup W_4
\subset U' \cup V'$,

\iind i.e., $U \cup V \lessarea U' \cup V'$.

\ind This shows that $\forall U,U',V,V':\poly(P)\ (U \lessarea U' \and V
\lesseqarea V' \and \disj(U',V') \imp U \cup V \lessarea U' \cup V')$.

\medbreak

\ind (xvi) is proved similarly to (xv), with $\lessarea,\subset$ replaced by
$\lesseqarea,\subseteq$.

\medbreak

\ind (xvii)

\ind Consider any polygons $U,U',V,V'$ in $P$ such that $U \samearea U'$ and
$V \samearea V'$ and $\disj(U,V)$ and $\disj(U',V')$.

\iind Choose discrete polygons $W_1,W_2,W_3,W_4$ in $P$ such that $U = W_1
\cong W_2 = U'$ and $V = W_3 \cong W_4 = V'$.

\iind By theorem~2.88(ii) $\disj(W_1,W_3)$ and $\disj(W_2,W_4)$,

\iind so by theorem~2.88(v) $\disj(W_1 \cup W_3)$ and $\disj(W_2 \cup W_4)$.

\iind Also, using theorem~4.120(vii), $U \cup V = W_1 \cup W_3 \cong W_2 \cup
W_4 = U' \cup V'$.

\iind Thus $U \cup V \samearea U' \cup V'$.

\ind This shows that $\forall U,U',V,V':\poly(P)\ (U \samearea U' \and
V \samearea V' \and \disj(U,V) \and \disj(U',V') \imp U \cup V \samearea U' \cup
V')$.

This proves the theorem. \qed }

\bigbreak\f
This concept of area comparison is inadequate to show that two triangles with
congruent bases and heights have the same area, even assuming the Euclidean
axioms, unless the Archimedean axiom is also assumed. Thus Hilbert [11, \S18]
proposes a second concept of area comparison, as follows. We shall see in the
next chapter that, given the Euclidean axioms, this has the desired property
(theorem~5.65).

\defn Define three relations between polygons in a plane $P$, $U \lesscontent
V$ or $V \morecontent U$ ($U$ has less content than $V$), $U \lesseqcontent V$
or $V \moreeqcontent U$ ($U$ has no more content than $V$), and $U \samecontent
V$ ($U$ has equal content to $V$), by
$$\eqalign{
&U \lesscontent V \iff \cr
&\exists W_1,W_2:\bpoly(P)\ (\disj(U,W_1) \and \disj(V,W_2) \and
W_1 \samearea W_2 \and U \cup W_1 \lessarea V \cup W_2) \cr
&U \lesseqcontent V \iff \cr
&\exists W_1,W_2:\bpoly(P)\ (\disj(U,W_1) \and \disj(V,W_2) \and
W_1 \samearea W_2 \and U \cup W_1 \lesseqarea V \cup W_2) \cr
&U \samecontent V \iff \cr
&\exists W_1,W_2:\bpoly(P)\ (\disj(U,W_1) \and \disj(V,W_2) \and
W_1 \samearea W_2 \and U \cup W_1 \samearea V \cup W_2).
}$$

\theorem 4.137. For any plane $P$,

\item{(i)} $\lesscontent$, $\lesseqcontent$ and $\samecontent$ respect
equality

\item{(ii)} $\forall U,V:\poly(P)\ (U \lessarea V \imp U \lesscontent V)$

\item{(iii)} $\forall U,V:\poly(P)\ (U \lesseqarea V \imp U \lesseqcontent V)$

\item{(iv)} $\forall U,V:\poly(P)\ (U \samearea V \imp U \samecontent V)$

\item{(v)} $\forall U,V:\poly(P)\ (U \samecontent V \imp U \lesseqcontent V)$

\item{(vi)} $\forall U,V:\poly(P)\ (U \lesscontent V \imp U \lesseqcontent V)$

\item{(vii)} the relations $\samecontent$ and $\lesseqcontent$ are reflexive on
polygons in $P$

\item{(viii)} the relation $\samecontent$ is symmetric on polygons in $P$

\item{(ix)} the relations $\lesscontent$, $\lesseqcontent$ and $\samecontent$
are transitive on bounded polygons in $P$

\item{(x)} $\forall U,V,W:\bpoly(P)\ (U \lesscontent V \and V \lesseqcontent
W \imp U \lesscontent W)$

\item{(xi)} $\forall U,V,W:\bpoly(P)\ (U \lesseqcontent V \and V \lesscontent
W \imp U \lesscontent W)$

\item{(xii)} $\forall U,U',V,V':\bpoly(P)\ (\disj(U',V') \and U \lesscontent U'
\and V \lesseqcontent V' \imp U \cup V \lesscontent U' \cup V')$

\item{(xiii)} $\forall U,U',V,V':\bpoly(P)\ (\disj(U',V') \and U
\lesseqcontent U' \and V \lesseqcontent V' \imp U \cup V \lesseqcontent U' \cup
V')$

\item{(xiv)} $\forall U,U',V,V':\bpoly(P)\ (\disj(U,V) \and \disj(U',V') \and U
\samecontent U' \and V \samecontent V' \imp U \cup V \samecontent U' \cup V')$

\item{(xv)} $\forall U,U',V,V':\bpoly(P)\ (\disj(U,V) \and \disj(U',V') \and U
\samecontent U' \and U \cup V \samecontent U' \cup V' \imp V \samecontent V')$.

\indentedlayout{

\proof

Consider any plane $P$.

\ind (i)

\ind $\lesscontent$, $\lesseqcontent$ and $\samecontent$ respect equality since
$\disj$, $\lessarea$, $\lesseqarea$ and $\samearea$ do.

\medbreak

\ind (ii)

\ind Consider any polygons $U,V$ in $P$ such that $U \lessarea V$.

\iind By theorem~2.86(vi) choose an uninhabited polygon $W$ in $P$.

\iind By theorem~2.92(iv) $W$ is bounded,

\iind so by theorem~2.88(vi) $\disj(U,W)$ and $\disj(V,W)$.

\iind By theorem~4.136(iv) $W \samearea W$.

\iind By theorem~2.88(vi) $U \cup W = U \lessarea V = V \cup W$,

\iind i.e., by theorem~4.136(i), $U \cup W \lessarea V \cup W$.

\iind This establishes that $U \lesscontent V$.

\ind This shows that $\forall U,V:\poly(P)\ (U \lessarea V \imp U \lesscontent
V)$.

\medbreak

\ind (iii, iv) are proved similarly to (ii).

\medbreak

\ind (v) follows immediately from theorem~4.136(ii).

\medbreak

\ind (vi) follows immediately from theorem~4.136(iii).

\medbreak

\ind (vii)

\ind By theorem~4.136(iv) and part~(iv), $\forall U,V:\poly(P)\ (U = V \imp U
\samearea V \imp {U \samecontent V})$.

\ind Then by part~(v) $\forall U,V:\poly(P)\ (U = V \imp U \samecontent V \imp U
\lesseqcontent V)$.

\medbreak

\ind (viii) is immediate from theorem~4.136(v).

\medbreak

\ind (ix)

\ind Consider any bounded polygons $U,V,W$ in $P$ such that $U \lesscontent V$
and $V \lesscontent W$.

\iind Choose bounded polygons $W_1,W_2,W_3,W_4$ in $P$ such that $\disj(U,W_1)$
and $\disj(V,W_2)$ and $\disj(V,W_3)$ and $\disj(W,W_4)$ and $W_1 \samearea W_2$
and $W_3 \samearea W_4$ and $U \cup W_1 \lessarea V \cup W_2$ and $V \cup W_3
\lessarea W \cup W_4$.

\iind By theorem~2.92(ii) $U \cup W_1$ and $W \cup W_4$ are bounded.

\iind By theorem~2.92(i) $W_3 \cap \compl{W_2}$ and $W_2 \cap \compl{W_3}$
are bounded.

\iind By theorem~4.118(iv) choose contralinear points $a,b,c\from P$ and
contralinear points $a',b',c'\from P$ such that $\triangle abc \cong
\triangle{a'}{b'}{c'}$, and a bounded polygon $W_5$ in $P$, such that
$T_{a'b'c'}^{abc}(W_3 \cap \compl{W_2},W_5)$ and $\disj(U \cup W_1, W_5)$.

\iind Similarly choose contralinear points $d,e,f\from P$ and
contralinear points $d',e',f'\from P$ such that $\triangle def \cong
\triangle{d'}{e'}{f'}$, and a bounded polygon $W_6$ in $P$, such that
$T_{d'e'f'}^{def}(W_2 \cap \compl{W_3},W_6)$ and $\disj(W \cup W_4, W_6)$.

\iind By theorem~4.136(ix) $W_3 \cap \compl{W_2} \samearea W_5$ and
$W_2 \cap \compl{W_3} \samearea W_6$.

\iind By theorem~2.92(ii) $W_1 \cup W_5$ and $W_4 \cup W_6$ are bounded.

\iind By theorem~2.88(ii) $\disj(U,W_5)$ and $\disj(W_1,W_5)$ and
$\disj(W,W_6)$ and $\disj(W_4,W_6)$.

\iind Also by theorem~2.91(x) $\disj(W_2, \compl{W_2})$ and
$\disj(W_3, \compl{W_3})$,

\iind so by theorem~2.88(ii) $\disj(W_2, W_3 \cap \compl{W_2})$
and $\disj(W_3, W_2 \cap \compl{W_3})$.

\iind Then
$$\eqqalign\quad{
W_1 \cup W_5 &\samearea W_2 \cup (W_3 \cap \compl{W_2})
&\text{by theorem~4.136(xvii)} \cr
&= W_2 \cup W_3 = W_3 \cup (W_2 \cap \compl{W_3}) &\text{by theorem~2.91(ix)}
\cr
&\samearea W_4 \cup W_6 &\text{by theorem~4.136(xvii)} \cr
}$$

\iind i.e., by theorem~4.136(i,vi), $W_1 \cup W_5 \samearea W_4 \cup W_6$.

\iind By theorem~2.88(ii) $\disj(V, W_3 \cap \compl{W_2})$ and
$\disj(V, W_2 \cap \compl{W_3})$.

\iind By theorem~2.88(iv) $\disj(U, W_1 \cup W_5)$ and $\disj(W, W_4 \cup W_6)$
and $\disj(V \cup W_2, W_3 \cap \compl{W_2})$ and $\disj(V \cup W_3, W_2 \cap
\compl{W_3})$.

\iind Hence
$$\kern-5pt\eqqalign\,{
U \cup W_1 \cup W_5
&\lessarea V \cup W_2 \cup (W_3 \cap \compl{W_2})
&\text{by theorem~4.136(ii,xv)} \cr
&= V \cup W_2 \cup W_3
= V \cup W_3 \cup (W_2 \cap \compl{W_3}) &\text{by theorem~2.91(ix)} \cr
&\lessarea W \cup W_4 \cup W_6 &\text{by theorem~4.136(ii,xv)} \cr
}$$

\iind i.e., by theorem~4.136(i,vi) $U \cup W_1 \cup W_5 \lessarea
W \cup W_4 \cup W_6$.

\iind Thus $U \lesscontent W$.

\ind This shows that $\forall U,V,W:\bpoly(P)\
({U \lesscontent V} \and V \lesscontent W \imp U \lesscontent W)$.

\ind The proofs that $\lesseqcontent$ and $\samecontent$ are transitive are
the same, with $\lesscontent$ replaced by $\lesseqcontent$ or $\samecontent$.

\medbreak

\ind (x,xi) are proved just like (ix), with $\lesscontent$ replaced by
$\lesseqcontent$ as required.

\medbreak

\ind (xii)

\ind Consider any bounded polygons $U,U',V,V'$ in $P$ such that
$\disj(U',V')$ and $U \lesscontent U'$ and $V \lesseqcontent V'$.

\iind Choose bounded polygons $W_1,W_1'$ in $P$ such that $\disj(U,W_1)$ and
$\disj(U',W_1')$ and $W_1 \samearea W_1'$ and $U \cup W_1 \lessarea U' \cup
W_1'$.

\iind Choose bounded polygons $W_2,W_2'$ in $P$ such that $\disj(V,W_2)$ and
$\disj(V',W_2')$ and $W_2 \samearea W_2'$ and $V \cup W_2 \lesseqarea V' \cup
W_2'$.

\iind By theorem~2.92(ii) $U \cup W_1$ and $V \cup W_2$ are bounded.

\iind By theorem~4.118(iv) choose contralinear points $a,b,c$ and contralinear
points $a^*,b^*,c^*$ in $P$ and a bounded polygon $U^{**}$ in $P$ such that
$\triangle abc \cong \triangle{a^*}{b^*}{c^*}$ and $T_{abc}^{a^*b^*c^*}(U \cup
W_1,U^{**})$ and $\disj(U^{**},V \cup W_2)$.

\iind Also choose the polygons $U^*$ and $W_1^*$ such that
$T_{abc}^{a^*b^*c^*}(U,U^*)$ and $T_{abc}^{a^*b^*c^*}(W_1,W_1^*)$.

\iind By theorem~4.117(xiv) $\disj(U^*,W_1^*)$.

\iind By theorem~4.117(xvi) $T_{abc}^{a^*b^*c^*}(U \cup W_1, U^* \cup W_1^*)$,

\iind so by theorem~4.117(iii) $U^{**} = U^* \cup W_1^*$,

\iind so by theorem~2.88(ii) $\disj(U^* \cup W_1^*, V \cup W_2)$,

\iind so by theorem~2.88(iv) $\disj(U^*,V)$ and $\disj(U^*,W_2)$ and
$\disj(W_1^*,V)$ and $\disj(W_1^*,W_2)$, so $\disj(U^* \cup V, W_1^* \cup W_2)$.

\iind By theorem~4.136(ix) $U \samearea U^*$ and $W_1 \samearea W_1^*$.

\iind Similarly we choose contralinear points $d,e,f$ and contralinear points
$d^*,e^*,f^*$ in $P$ and polygons $U^\dagger,W_1^\dagger$ in $P$ such that
$\triangle def \cong \triangle{d^*}{e^*}{f^*}$ and
$T_{def}^{d^*e^*f^*}(U',U^\dagger)$ and $T_{def}^{d^*e^*f^*}(W_1',W_1^\dagger)$
and $\disj(U^\dagger,W_1^\dagger)$ and $T_{def}^{d^*e^*f^*}(U' \cup W_1',
U^\dagger \cup W_1^\dagger)$ and $\disj(U^\dagger \cup W_1^\dagger, V' \cup
W_2')$ and $\disj(U^\dagger,V')$ and $\disj(U^\dagger,W_2')$ and
$\disj(W_1^\dagger,V')$ and $\disj(W_1^\dagger,W_2')$ and $\disj(U^\dagger \cup
V', W_1^\dagger \cup W_2')$ and $U' \samearea U^\dagger$ and $W_1' \samearea
W_1^\dagger$.

\iind Then $W_1^* \samearea W_1 \samearea W_1' \samearea W_1^\dagger$,

\iind i.e., by theorem~4.136(vi) $W_1^* \samearea W_1^\dagger$,

\iind so by theorem~4.136(xvii) $W_1^* \cup W_2 \samearea W_1^\dagger \cup
W_2'$.

\iind Moreover, by theorem~4.136(ix) $U^* \cup W_1^* \samearea U \cup W_1
\lessarea U' \cup W_1' \samearea U^\dagger \cup W_1^\dagger$,

\iind i.e., by theorem~4.136(ii,vii,viii) $U^* \cup W_1^* \lessarea
U^\dagger \cup W_1^\dagger$.

\iind Then by theorem~4.136(xv) $U^* \cup W_1^* \cup V \cup W_2 \lessarea
U^\dagger \cup W_1^\dagger \cup V' \cup W_2'$.

\iind This verifies that $U^* \cup V \lesscontent U^\dagger \cup V'$.

\iind By theorem~4.136(ii,xvi) $U \cup V \lesseqarea U^* \cup V$ and by
theorem~4.136(xvii) $U^\dagger \cup V' \samearea U' \cup V'$.

\iind Combining these gives $U \cup V \lesseqarea U^* \cup V \lesscontent
U^\dagger \cup V' \samearea U' \cup V'$.

\iind By theorem~4.117(xvii) $U^*$ and $U^\dagger$ are bounded,

\iind so by theorem~2.92(ii) $U \cup V$ and $U^* \cup V$ and $U^\dagger \cup V'$
and $U' \cup V'$ are bounded.

\iind Hence by parts~(iii,iv,v,x,xi) $U \cup V \lesscontent U' \cup V'$.

\ind This shows that $\forall U,U',V,V':\bpoly(P)\ (\disj(U',V')
\and U \lesscontent U' \and V \lesseqcontent V' \imp U \cup V \lesscontent U'
\cup V')$.

\medbreak

\ind (xiii) is proved like (xii), with $\lessarea$ replaced by
$\lesseqarea$.

\medbreak

\ind (xiv) is proved like (xii), with $\lessarea$ and $\lesseqarea$
replaced by $\samearea$; the extra condition $\disj(U,V)$ is needed to show $U
\cup V \samearea U^* \cup V$ using theorem~4.136(xvii).

\medbreak

\ind (xv)

\ind Consider any bounded polygons $U,U',V,V'$ in $P$ such that $\disj(U,V)$
and $\disj(U',V')$ and $U \samecontent U'$ and $U \cup V \samecontent U' \cup
V'$.

\iind Choose bounded polygons $W_1,W_1'$ in $P$ such that $\disj(U,W_1)$ and
$\disj(U',W_1')$ and $W_1 \samearea W_1'$ and $U \cup W_1 \samearea U' \cup
W_1'$.

\iind Choose bounded polygons $W_2,W_2'$ in $P$ such that $\disj(U \cup V,
W_2)$ and $\disj(U' \cup V', W_2')$ and $W_2 \samearea W_2'$ and $U \cup V \cup
W_2 \samearea U' \cup V' \cup W_2'$.

\iind By theorem~2.92(ii) $U \cup V \cup W_2$ is bounded,

\iind so by theorem~4.118(iv) choose contralinear points $a,b,c$ and
contralinear points $a^*,b^*,c^*$ in $P$ and a bounded polygon $W_1^*$ in $P$
such that $\triangle abc \cong \triangle{a^*}{b^*}{c^*}$ and
$T_{abc}^{a^*b^*c^*}(W_1,W_1^*)$ and $\disj(W_1^*, U \cup V \cup W_2)$.

\iind By theorem~2.88(iv) $\disj(U, W_2)$ and $\disj(V, W_2)$ and
$\disj(W_1^*, U)$ and $\disj(W_1^*, V)$ and $\disj(W_1^*, W_2)$.

\iind Similarly by theorem~2.92(ii) $U' \cup V' \cup W'_2$ is bounded,

\iind so by theorem~4.118(iv) choose contralinear points $d,e,f$ and
contralinear points $d^*,e^*,f^*$ in $P$ and a bounded polygon $W_1^\dagger$ in
$P$ such that $\triangle def \cong \triangle{d^*}{e^*}{f^*}$ and
$T_{def}^{d^*e^*f^*}(W_1',W_1^\dagger)$ and $\disj(W_1^\dagger, U' \cup V' \cup
W_2')$.

\iind By theorem~2.88(iv) $\disj(U', W_2')$ and $\disj(V', W_2')$ and
$\disj(W_1^\dagger, U')$ and $\disj(W_1^\dagger, V')$ and $\disj(W_1^\dagger,
W_2')$.

\iind Hence $\disj(U \cup W_1^* \cup W_2, V)$ and $\disj(U' \cup
W_1^\dagger \cup W_2', V')$.~(1)

\iind By theorem~4.136(ix) $W_1 \samearea W_1^*$ and $W_1' \samearea
W_1^\dagger$,

\iind so by theorem~4.136(xvii) $U \cup W_1^* \samearea U \cup W_1 \samearea U'
\cup W_1' \samearea U' \cup W_1^\dagger$,

\iind i.e., by theorem~4.136(vi), $U \cup W_1^* \samearea U' \cup W_1^\dagger$.

\iind Also by theorem~2.88(iv) $\disj(U \cup W_1^*, W_2)$ and $\disj(U' \cup
W_1^\dagger, W_2')$,

\iind so by theorem~4.136(xvii) $U \cup W_1^* \cup W_2 \samearea U' \cup
W_1^\dagger \cup W_2'$.~(2)

\iind Recall that $\disj(W_1^*, U \cup V \cup W_2)$ and
$\disj(W_1^\dagger, U' \cup V' \cup W_2')$;

\iind we also have $W_1^* \samearea W_1 \samearea W_1' \samearea W_1^\dagger$

\iind i.e., by theorem~4.136(vi), $W_1^* \samearea W_1^\dagger$;

\iind so by theorem~4.136(xvii) $U \cup V \cup W_2 \cup W_1^* \samearea U' \cup
V' \cup W_2' \cup W_1^\dagger$.~(3)

\iind (1), (2) and (3) verify that $V \samecontent V'$.

\ind This shows that $\forall U,U',V,V':\bpoly(P)\ (\disj(U,V) \and \disj(U',V')
\and U \samecontent U' \and U \cup V \samecontent U' \cup V' \imp V \samecontent
V')$.

\smallskip

This proves the theorem. \qed }

\subhead{4.15. The congruence topology}

\defn The \i{congruence topology} on the set of points $\P$ is defined as
follows: a set $S \subseteq \P$ is \i{open} iff
$$ \forall a:S\ \exists^\# c,d\ \forall e\ (\seg ea \shorter \seg cd \imp e:S)
$$
iff
$$ \forall a:S\ \exists b\ \exists^\# c,d\ (\seg ab \shorter \seg cd \and
\forall e\ (\seg eb \shorter \seg cd \imp e:S)). $$

\theorem 4.138.

\item{(i)} The two conditions for an open set are equivalent.

\item{(ii)} This defines a topology on $\P$.

\indentedlayout{

\proof

(i)

Consider any set $S \subseteq \P$.

\ind Suppose $\forall a:S\ \exists b\ \exists^\# c,d\ (\seg ab \shorter \seg cd
\and \forall e\ (\seg eb \shorter \seg cd \imp e:S))$.

\iind Consider any point $a:S$.

\iiind Choose points $b,c,d$ according to the hypothesis.

\iiind By theorem~4.6(ii) choose points $g,h$ such that $\seg ab \shorter
\seg gh \shorter \seg cd$.

\iiind By theorem~4.4(i) (positive line segments) $g \apart h$ and $c \apart d$.

\iiind By theorem~4.94(v) choose separate points $c',d'$ such that
$\seg gh + \seg{c'}{d'} \cong \seg cd$.

\iiind Consider any point $e$ such that $\seg ea \shorter \seg{c'}{d'}$.

\iiiind Since $\seg ea \shorter \seg{c'}{d'}$ and $\seg ab \shorter \seg gh$,
theorem~4.96(iv) gives $\seg eb \shorter \seg{c'}{d'} + \seg gh \cong \seg gh +
\seg{c'}{d'} \cong \seg cd$,

\iiiind so $e:S$.

\iiind This shows that $\forall e\ (\seg ea \shorter \seg{c'}{d'} \imp e:S)$.

\iiind Thus $\exists^\# c,d\ \forall e\ (\seg ea \shorter \seg cd \imp
e:S)$.

\iind This shows that $\forall a:S\ \exists^\# c,d\ \forall e\ (\seg ea
\shorter \seg cd \imp e:S)$.

\ind This shows that $\forall a:S\ \exists b\ \exists^\# c,d\ (\seg ab \shorter
\seg cd \and \forall e\ (\seg eb \shorter \seg cd \imp e:S))$ implies $\forall
a:S\ \exists^\# c,d\ \forall e\ (\seg ea \shorter \seg cd \imp e:S)$.

\ind The converse is immediate (choose $b \equiv a$).

This shows that the two conditions are equivalent.

\medbreak

(ii)

It is immediate that $\emptyset$ and $\P$ are open.

Consider any set $\Cal C$ of open sets.

\ind Consider any point $a:\bigcup\Cal C$.

\iind Choose a set $S:\Cal C$ such that $a:S$.

\iind Choose separate points $c,d$ such that $\forall e\ (\seg ea \shorter
\seg cd \imp e:S)$.

\iind Then $\forall e\ (\seg ea \shorter \seg cd \imp e:\bigcup\Cal C)$.

\iind Thus $\exists^\# c,d\ \forall e\ (\seg ea \shorter \seg cd \imp
e:\bigcup\Cal C)$.

\ind This shows that $\forall a:\bigcup\Cal C\ \exists^\# c,d\ \forall e\ (\seg
ea \shorter \seg cd \imp e:\bigcup\Cal C)$,

\ind i.e., $\bigcup\Cal C$ is open.

This shows that the union of any set of open sets is open.

Consider any open sets $S,T$.

\ind Consider any point $a:S\cap T$.

\iind Then $a:S,T$,

\iind so choose separate points $c_1,d_1$ and separate points $c_2,d_2$ such
that $\forall e\ (\seg ea \shorter \seg{c_1}{d_1} \imp e:S)$ and $\forall e\
(\seg ea \shorter \seg{c_2}{d_2} \imp e:T)$.

\iind By theorem~4.12(i) choose separate points $c,d$ such that $\seg cd
\shorter \seg{c_1}{d_1},\seg{c_2}{d_2}$.

\iind Then, for any point $e$, if $\seg ea \shorter \seg cd$ then
$\seg ea \shorter \seg{c_1}{d_1},\seg{c_2}{d_2}$, so $e:S,T$, so $e:S \cap T$.

\iind Thus $\exists^\# c,d\ \forall e\ (\seg ea \shorter \seg cd \imp e:S \cap
T)$.

\ind This shows that $\forall a:S\cap T\ \exists^\# c,d\ \forall e\ (\seg ea
\shorter \seg cd \imp e:S \cap T)$,

\ind i.e., $S \cap T$ is open.

This shows that the intersection of two open sets is open.

Hence this is a topology. \qed }

\medbreak\f
The congruence topology can be restricted to the points of a line or a plane.
This gives the \i{congruence topology on the line or plane}.

\theorem 4.139. On a plane, the congruence topology is equivalent to the
order topology (defined in \S2.11).

\indentedlayout{

\proof

Consider any plane $P$.

\ind Consider any set $S\subseteq points(P)$ that is open in the congruence
topology on $P$.

\iind Consider any point $a:S$.

\iiind Choose separate points $c,d$ such that $\forall e\ (\seg ea \shorter
\seg cd \imp e:S)$.

\iiind By theorem~4.126(ii) choose contralinear points $a^*,b^*,c^*$ such
that $a \in \int_P \tricell{a^*}{b^*}{c^*}$ and $\forall e\from \int_P
\tricell{a^*}{b^*}{c^*}\ \seg ea \shorter \seg cd$.

\iiind Then $\forall e\from \int_P \tricell{a^*}{b^*}{c^*}\ e:S$.

\iiind Thus $\exists^\text{cl} a^*,b^*,c^*\ (a \in \int_P
\tricell{a^*}{b^*}{c^*} \and \forall e\from \int_P \tricell{a^*}{b^*}{c^*}\
e:S)$.

\iind This shows that $\forall a:S\ \exists^\text{cl} a^*,b^*,c^*\ (a \in \int_P
\tricell{a^*}{b^*}{c^*} \and \forall e\from \int_P \tricell{a^*}{b^*}{c^*}\
e:S)$.

\iind Thus $S$ is open in the order topology on $P$.

\ind This shows that any set open in the congruence topology is open in the
order topology on $P$.

\ind Conversely consider any set $S \subseteq points(P)$ that is open in the
order topology on $P$.

\iind Consider any point $a:S$.

\iiind Choose a cell $C$ in $P$ such that $a \in \int_P C$ and $\forall
b\from\int_P C\ b:S$.

\iiind By theorem~4.126(i) choose separate points $c,d$ such that $\forall b\
(\seg ba \shorter \seg cd \imp b\from\int_P C)$.

\iiind Then $\forall b\ (\seg ba \shorter \seg cd \imp b:S)$.

\iiind Thus $\exists^\# c,d\ \forall b\ (\seg ba \shorter \seg cd \imp b:S)$.

\iind This shows that $\forall a:S\ \exists^\# c,d\ \forall b\ (\seg ba
\shorter \seg cd \imp b:S)$,

\iind i.e., $S$ is open in the congruence topology on $P$.

\ind This shows that any set open in the order topology is open in the
congruence topology on $P$.

\ind Thus the congruence and order topologies on $P$ are equivalent.

This proves the theorem. \qed }

\subhead{4.16. Triple models}
In this section we work in $\IOCG(\Cal R)\equiv\iocgeom{_0}$, the triple model
of incidence-order-congruence geometry, defined in \S0.22, based on a
substantial Pythagorean ordered field $\Cal R$. In this section \ic{point},
\ic{line} and \ic{plane} mean element of $\P_0$, element of $\L_0$, and element
of $\Pl_0$, respectively. We drop the $0$ subscript on the relations $\in_0$,
$\out_0$, $\B_0$, $\shorter_0$, $\cong_0$ and $\incong_0$.

Note that we must assume $\Cal R$ is a field here, rather than a division
algebra as we did for incidence-order geometry in \S2.12, i.e., we must assume
that multiplication is commutative, for the sake of the next theorem.

\theorem 4.140. For any substantial Pythagorean ordered field $\Cal R$, the
triple model $\IOCG(\Cal R)$ is an incidence-order-congruence geometry.

\indentedlayout{

\proof Theorem~2.117 tells us that $\iogeom{_0}$ is an incidence-order geometry,
so it remains only to verify the congruence axioms~4.1--4.7.

\medbreak

\i{Axiom 4.1.}

Consider any points $a,b,c,d$ such that $\seg ab \shorter \seg cd$ and $\seg cd
\shorter \seg ab$.

\ind Then $\norm{b-a}^2 < \norm{d-c}^2 < \norm{b-a}^2$,

\ind which is impossible.

This shows that $\forall a,b,c,d\ \NOT(\seg ab \shorter \seg cd \and \seg cd
\shorter \seg ab)$.

Consider any points $a,b,c,d,e,f$ such that $\seg ab \shorter \seg ef$.

\ind Then $\norm{b-a}^2 < \norm{f-e}^2$,

\ind so $\norm{b-a}^2 < \norm{d-c}^2 \OR \norm{d-c}^2 < \norm{f-e}^2$,

\ind so $\seg ab \shorter \seg cd \OR \seg cd \shorter \seg ef$.

This shows that $\forall a,b,c,d,e,f\ (\seg ab \shorter \seg ef \imp \seg ab
\shorter \seg cd \OR \seg cd \shorter \seg ef)$.

Thus $\shorter$ is a linear order on line segments.

Consider any points $a,b,a',b',c,d$ such that $\seg ab \shorter \seg cd$.

\ind Then $\norm{b-a}^2 < \norm{d-c}^2$,

\ind so $\norm{b-a}^2 < \norm{b'-a'}^2 \OR \norm{b'-a'}^2 < \norm{d-c}^2$.

\ind Suppose $\norm{b-a}^2 < \norm{b'-a'}^2$.

\iind Then by theorem~0.51(iii) $b-a \apart b'-a'$ and $b-a \apart -(b'-a')$,

\iind so $b-b' \apart a-a'$ and $b-a' \apart a-b'$,

\iind so $b-b' \apart 0 \OR 0 \apart a-a'$ and $b-a' \apart 0 \OR 0 \apart
a-b'$,

\iind so $b \apart b' \OR a \apart a'$ and $b \apart a' \OR a \apart b'$,

\iind so $\seg ab \apart \seg{a'}{b'}$.

\ind This shows that $\norm{b-a}^2 < \norm{b'-a'}^2 \imp \seg ab \apart
\seg{a'}{b'}$.

\ind And of course $\norm{b'-a'}^2 < \norm{d-c}^2 \imp
\seg{a'}{b'} \shorter \seg cd$.

\ind Hence $\seg ab \apart \seg{a'}{b'} \OR \seg{a'}{b'} \shorter \seg cd$.

This shows that $\forall a,b,a',b',c,d\ (\seg ab \shorter \seg cd \imp \seg ab
\apart \seg{a'}{b'} \OR \seg{a'}{b'} \shorter \seg cd)$.

Similarly $\forall a,b,c,d,c',d'\ (\seg ab \shorter \seg cd \imp \seg ab
\shorter \seg{c'}{d'} \OR \seg{c'}{d'} \apart \seg cd)$.

Thus $\shorter$ respects apartness.

\medbreak

\i{Axiom 4.2.}

Consider any points $a,b,a',c'$ such that $a \apart b$ and $a' \apart c'$.

\ind Choose a point $b' \equiv a' - \frac{\norm{b-a}}{\norm{c'-a'}}(c'-a')$.

\ind Then $a'-b' = \frac{\norm{b-a}}{\norm{c'-a'}}(c'-a')$, where
$\frac{\norm{b-a}}{\norm{c'-a'}} > 0$,

\ind so $c'-a' \isosense a'-b'$,

\ind so $\B(c',a',b')$.

\ind Also, $\norm{b'-a'} = \frac{\norm{b-a}}{\norm{c'-a'}}\norm{c'-a'} =
\norm{b-a}$,

\ind so $\C ab$.

This shows that $\forall^\#a,b\ \forall^\# a',c'\ \exists b'\ (\B(c',a',b') \and
\C ab)$.

\medbreak

\i{Axiom 4.3.}

Consider any points $a,b,c,d$ such that $\apart\!(b,c,d)$.

\ind Define a triple $x \equiv d-c \apart \0$.

\ind Define a point $a^* \equiv
\frac{(d-a)\cdot x}{\norm x^2}c + \frac{(a-c)\cdot x}{\norm x^2}d$.

\ind Then $a^*-c = \frac{(a-c)\cdot x}{\norm x^2}(d-c) \propto d-c$,

\ind so $a^* \in cd$. (1)

\ind Also, $a-a^* = \frac{(d-a)\cdot x}{\norm x^2}(a-c) +
\frac{(a-c)\cdot x}{\norm x^2}(a-d)$,

\ind so $(a-a^*)\cdot x = 0$. (2)

\ind Define a point $d' \equiv 2a^* - d$.

\ind Then by (1) $d'-c = 2(a^*-c) - (d-c) \propto d-c$,

\ind so $d' \in cd$. (3)

\ind Consider any point $p \apart d,d'$.

\iind Then $\norm{p-d}^2 \apart 0$,

\iind so $\norm{p-d}^2\norm x^2 \apart 0$,

\iind so by theorem~0.55(x) $((p-d)\cdot x)^2 \apart 0 \OR \norm{(p-d)\times
x}^2 \apart 0$,

\iind so $(p-d)\cdot x \apart 0 \OR (p-d)\times x \apart \0$. (4)

\iind Similarly, $(p-d')\cdot x \apart 0 \OR (p-d')\times x \apart \0$. (5)

\iind Suppose $(p-d)\times x \apart \0$.

\iiind Then by theorem~0.55(ii) $p-d \propapart x$,

\iiind so by theorem~0.45(v) $p-c = (p-d) + x \propapart x$,

\iiind so $p \out cd$.

\iind This shows that $(p-d)\times x \apart \0 \imp p \out cd$. (6)

\iind Suppose $(p-d')\times x \apart \0$.

\iiind Then by theorem~0.55(ii) $p-d' \propapart x$,

\iiind so, by (3) and theorem~0.45(v), $p-c = (p-d') + (d'-c) \propapart x$,

\iiind so $p \out cd$.

\iind This shows that $(p-d')\times x \apart \0 \imp p \out cd$. (7)

\iind Suppose $(p-d)\cdot x \apart 0$ and $(p-d')\cdot x \apart 0$.

\iiind Then
$$\eqqalign{\hskip-73pt}{
0 &\apart ((p-d)\cdot x)((p-d')\cdot x) &\cr
&= ((p-d)\cdot x)((p+d-2a^*)\cdot x) &\cr
&= ((p-d)\cdot x)((p+d-2a)\cdot x) &\text{by (2)}\cr
&= ((p-a)\cdot x)^2 - ((d-a)\cdot x)^2 &\cr
&= \norm{p-a}^2\norm x^2 - \norm{(p-a)\times x}^2 -
\norm{d-a}^2\norm x^2 + \norm{(d-a)\times x}^2
&\cr&
&\text{by theorem~0.55(x)}\cr
}$$

\iiind so $\norm{p-a}^2\norm x^2 - \norm{d-a}^2\norm x^2 \apart 0 \OR
\norm{(p-a)\times x}^2 - \norm{(d-a)\times x}^2 \apart 0$,

\iiind so $\norm{d-a}^2\norm x^2 \apart \norm{p-a}^2\norm x^2 \OR
\norm{(p-a)\times x}^2 \apart \norm{(d-a)\times x}^2$,

\iiind so by theorem~0.51(iii)
$\norm{d-a}^2 \apart \norm{p-a}^2 \OR (p-a)\times x \apart (d-a)\times x$,

\iiind so $\seg ad \incong \seg ap \OR (p-d)\times x \apart \0$,

\iiind so by (6) $\seg ad \incong \seg ap \OR p \out cd$.

\iind This shows that $(p-d)\cdot x \apart 0 \and (p-d')\cdot x \apart 0 \imp
\seg ad \incong \seg ap \OR p \out cd$. (8)

\iind By (4), (5), (6), (7) and (8), $\seg ad \incong \seg ap \OR p \out cd$.

\ind This shows that $\forall p\apart d,d'\ (\seg ad \incong \seg ap \OR p \out
cd)$. (9)

\ind Now, since $b \apart c$, we have $b \apart d' \OR d' \apart c$,

\ind so, since also $b,c \apart d$, (9) gives $\seg ad \incong \seg ab \OR b
\out cd \OR \seg ad \incong \seg ac$,

\ind so $\seg ad \incong \seg ab;\seg ac \OR d \out bc$.

This shows that $\forall a\ \forall^\# b,c,d\ (\seg ad \incong \seg ab;\seg ac
\OR d \out bc)$.

\medbreak

\i{Axiom 4.4.}

First some preliminary lemmas.

Consider any points $a,a',b,c,d$ such that $\seg ab \shorter \seg cd$.

\ind Then $\norm{b-a}^2 < \norm{d-c}^2$,

\ind so $\norm{b-a}^2 < \norm{b-a'}^2 \OR \norm{b-a'}^2 < \norm{d-c}^2$,

\ind so by theorem~0.51(iii) $b-a \apart b-a' \OR \seg{a'}b \shorter \seg cd$,

\ind so $a \apart a' \OR \seg{a'}b \shorter \seg cd$.

This shows that $\forall a,a',b,c,d\ (\seg ab \shorter \seg cd \imp a \apart a'
\OR \seg{a'}b \shorter \seg cd)$.~(1)

Similarly $\forall a,b,c,c',d\ (\seg ab \shorter \seg cd \imp \seg ab \shorter
\seg{c'}d \OR c' \apart c)$.~(2)

Consider any points $a,b,c,d$ such that $\seg ab \shorter \seg cd$.

\ind Then $0 \le \norm{b-a}^2 < \norm{d-c}^2$,

\ind so by theorem~0.51(ii) $\0 \apart d-c$,

\ind so $c \apart d$.

This shows that $\forall a,b,c,d\ (\seg ab \shorter \seg cd \imp c \apart
d)$~(3)

Consider any points $a,b,c,d$ such that $a \apart b$.

\ind Then $0 < \norm{b-a}^2$,

\ind Then $0 < \norm{d-c}^2 \OR \norm{d-c}^2 < \norm{b-a}^2$,

\ind so by theorem~0.51(ii) $\0 \apart d-c \OR \seg cd \shorter \seg ab$.

\ind so $c \apart d \OR \seg cd \shorter \seg ab$.

This shows that $\forall a,b,c,d\ (a \apart b \imp c \apart d \OR \seg cd
\shorter \seg ab)$.~(4)

Consider any points $a,b,c,a',b',c'$ such that $\l bc$.

\ind By (1) and (2), $b \apart a \OR \l ac \OR a' \apart b'$,

\ind so, by (4), $a \apart b \OR \l ac \OR \s ab$.~(5)

\ind By (3), $b \apart c$,

\ind so $\norm{b-c}^2 > 0$,

\ind so $\norm{b-c}^2 > (a-c)\cdot(b-c) \OR (a-c)\cdot(b-c) > 0$.

\ind Suppose $\norm{b-c}^2 > (a-c)\cdot(b-c)$.

\iind Then $(b-c)\cdot(b-c) > (a-c)\cdot(b-c)$,

\iind so $b\cdot(b-c) > a\cdot(b-c)$;

\iind and in any case $(b-c)\cdot(b-c) > 0$, so $b\cdot(b-c) > c\cdot(b-c)$;

\iind thus by theorem~2.120 $b \out \seg ac$.

\ind This shows that $\norm{b-c}^2 > (a-c)\cdot(b-c) \imp b \out \seg ac$.

\ind By theorem~0.48(v) $(a-c)\cdot(b-c) > 0 \imp a \apart c$.

\ind Thus $b \out \seg ac \OR a \apart c$.~(6)

\ind Suppose $a \apart b,c$.

\iind Choose a point $d \equiv \frac{(c-b)\cdot(c-a)}{\norm{c-a}^2}a +
\frac{(b-a)\cdot(c-a)}{\norm{c-a}^2}c$.

\iind Then $a-d = \frac{(b-a)\cdot(c-a)}{\norm{c-a}^2}(a-c) \propto c-a$,~(7)

\iind and $c-d = \frac{(c-b)\cdot(c-a)}{\norm{c-a}^2}(c-a) \propto c-a$,~(8)

\iind and $b-d = \frac{(c-b)\cdot(c-a)}{\norm{c-a}^2}(b-a) +
\frac{(b-a)\cdot(c-a)}{\norm{c-a}^2}(b-c)$,

\iind so $(b-d)\cdot(c-a) = 0$,

\iind so, using (7) and (8), $(b-d)\cdot(a-d) = 0$ and $(b-d)\cdot(c-d)=0$.~(9)

\iind Suppose $b \apart d$.

\iiind Then $(b-d)\cdot(b-d) > 0$,

\iiind so, using (9), $(b-d)\cdot b > (b-d)\cdot d = (b-d)\cdot a = (b-d)\cdot
c$,

\iiind so by theorem~2.120 $b \out \seg ac$.

\iind This shows that $b \apart d \imp b \out \seg ac$.~(10)

\iind Suppose $(b-a)\cdot(c-a) < 0$.

\iiind We also have $(a-c)\cdot(a-c) > 0$,

\iiind so $b\cdot(a-c) > a\cdot(a-c) > c\cdot(a-c)$,

\iiind so by theorem~2.120 $b \out \seg ac$.

\iind This shows that $(b-a)\cdot(c-a) < 0 \imp b \out \seg ac$.~(11)

\iind Suppose $(c-b)\cdot(c-a) < 0$.

\iiind We also have $(c-a)\cdot(c-a) > 0$,

\iiind so $b\cdot(c-a) > c\cdot(c-a) > a\cdot(c-a)$,

\iiind so by theorem~2.120 $b \out \seg ac$.

\iind This shows that $(c-b)\cdot(c-a) < 0 \imp b \out \seg ac$.~(12)

\iind Since $b\apart a$ we have $b \apart d \OR d \apart a$,~(13)

\iind and since $b \apart c$ we have $b \apart d \OR d \apart c$.~(14)

\iind Suppose $d \apart a,c$.

\iiind Then $d-a, c-d \apart \0$ and $\norm{d-a},\norm{c-d} > 0$,

\iiind so, by (7), (8) and theorem~0.42(iii), $(b-a)\cdot(c-a) \apart 0$ and
$(c-b)\cdot(c-a) \apart 0$,~(15)

\iiind Suppose $(b-a)\cdot(c-a) > 0$ and $(c-b)\cdot(c-a) > 0$.

\iiiind Then by (7) and (8)
$$ \norm{c-d} + \norm{d-a}
= \tfrac{(c-b)\cdot(c-a)}{\norm{c-a}} + \tfrac{(b-a)\cdot(c-a)}{\norm{c-a}}
= \tfrac{(c-a)\cdot(c-a)}{\norm{c-a}}
= \norm{c-a}.~(16) $$

\iiiind Then $\norm{d-a} < \norm{c-a}$, so $\seg ad \shorter \seg ac$,

\iiiind so, by (1) and (2), $d \apart b \OR \s ab \OR b' \apart c' \OR
\seg{a'}{c'} \shorter \seg ac$.~(17)

\iiiind Also, since $\l bc$, (1) gives $b \apart d \OR \seg dc \longer
\seg{b'}{c'}$.~(18)

\iiiind Suppose $b' \apart c'$ and $\seg dc \longer \seg{b'}{c'}$.

\iiiiind By (16) $\norm{c-d} < \norm{c-a}$,

\iiiiind so $\seg{b'}{c'} \shorter \seg dc \shorter \seg ac$,

\iiiiind so by (1) $b' \apart a' \OR \seg{a'}{c'} \shorter \seg ac$.~(19)

\iiiiind Moreover, since $a \apart c$, (4) gives $a' \apart c' \OR \seg{a'}{c'}
\shorter \seg ac$.~(20)

\iiiiind Suppose $a' \apart b',c'$.

\iiiiiind Then
$$\hskip-84pt\eqqalign{}{
\norm{c'-a'} + \norm{d-a}
&\le \norm{c'-b'} + \norm{b'-a'} + \norm{d-a} &\text{by theorem~0.51(viii$'$)}
\cr
&< \norm{c-d} + \norm{b'-a'} + \norm{d-a}
&\text{since $\seg dc \longer \seg{b'}{c'}$} \cr
&= \norm{c-a} + \norm{b'-a'} &\text{by (16),} \cr
}$$

\iiiiiind so $\norm{c'-a'} < \norm{c-a} \OR \norm{d-a} < \norm{b'-a'}$,

\iiiiiind so $\seg{a'}{c'} \shorter \seg ac \OR \seg ad \shorter \seg{a'}{b'}$,

\iiiiiind so by (1) $\seg{a'}{c'} \shorter \seg ac \OR d \apart b \OR \s ab$.

\iiiiind This shows that $a' \apart b',c' \imp
\seg{a'}{c'} \shorter \seg ac \OR d \apart b \OR \s ab$.

\iiiiind Hence by (19) and (20) $b \apart d \OR \seg{a'}{c'} \shorter \seg ac
\OR \s ab$.

\iiiind This shows that $b' \apart c' \and \seg dc \longer \seg{b'}{c'} \imp
b \apart d \OR \seg{a'}{c'} \shorter \seg ac \OR \s ab$.

\iiiind Hence by (17) and (18) $b \apart d \OR \l ac \OR \s ab$.

\iiind This shows that $(b-a)\cdot(c-a) > 0 \and (c-b)\cdot(c-a) > 0 \imp
b \apart d \OR \l ac \OR \s ab$.

\iiind Hence, by (10), (11), (12) and (15), $b \out \seg ac \OR \l ac \OR \s
ab$.

\iind This shows that $d \apart a,c \imp b \out \seg ac \OR \l ac \OR \s
ab$.

\iind Hence, by (10), (13), (14), $b \out \seg ac \OR \l ac \OR \s ab$.

\ind This shows that $a \apart b,c \imp b \out \seg ac \OR \l ac
\OR \s ab$.

\ind Hence, by (5) and (6), $b \out \seg ac \OR \l ac \OR \s ab$.

This shows that $\forall a,b,c,a',b',c'\ (\l bc \imp b \out \seg ac \OR \l ac
\OR \s ab)$.

\medbreak

\i{Axiom 4.5.}

Consider any contralinear points $a,b,c$ and any contralinear points $a',b',d'$
such that $\C ab$.

\ind Define triples $x \equiv (d'-a')\times(b'-a')$ and $y \equiv x \times
(b'-a')$.

\ind Theorem~0.55(vi) gives $(b'-a')\cdot x = 0$ (1) and $(d'-a')\cdot x = 0$
(2) and $(b'-a')\cdot y = 0$ (3) and $y \cdot x = 0$ (4).

\ind Now, $c \out ab$, so $c-a \propapart b-a$,

\ind so by theorem~0.55(ii) $(c-a)\times(b-a) \apart \0$,

\ind so $\norm{(c-a)\times(b-a)} > 0$. (5)

\ind Similarly, $d' \out a'b'$, so $d'-a' \propapart b'-a'$,

\ind so by theorem~0.55(ii) $x \apart \0$, (6)

\ind so, by theorem~0.55(x) and (1),
$\norm y^2 = \norm x^2 \norm{b'-a'}^2 - ((b'-a') \cdot x)^2 = \norm x^2
\norm{b'-a'}^2 > 0$,

\ind so $y \apart \0$. (7)

\ind Choose a point $c' \equiv \frac{(b-c)\cdot(b-a)}{\norm{b-a}^2}a' +
\frac{(c-a)\cdot(b-a)}{\norm{b-a}^2}b' +
\frac{\norm{(c-a)\times(b-a)}}{\norm{b-a}\norm y}y$.

\ind Then $c'-a' = \frac{(c-a)\cdot(b-a)}{\norm{b-a}^2}(b'-a') +
\frac{\norm{(c-a)\times(b-a)}}{\norm{b-a}\norm y}y$, (8)

\ind so, by (1) and (4), $(c'-a') \cdot x = 0$, (9)

\ind and, by (3), (5) and (7),
$(c'-a')\cdot y = 0 + \frac{\norm{(c-a)\times(b-a)}\norm y}{\norm{b-a}} > 0$.
(10)

\ind Also,
$$\eqqalignno\quad{
(a'-d')\cdot y
&= (a'-d')\cdot(x \times (b'-a')) &\cr
&= x \cdot ((b'-a')\times(a'-d')) &\text{by theorem~0.55(v)} \cr
&= \norm x^2 >0 &\text{by (6)}\cr
}{(11)}$$

\ind and so, adding this to (10), $(c'-d')\cdot y > 0$. (12)

\ind This allows us to choose a point $e' \equiv \frac{(c'-a')\cdot
y}{(c'-d')\cdot y}d' + \frac{(a'-d')\cdot y}{(c'-d')\cdot y}c'$.

\ind Then $e'-a' = \frac{(c'-a')\cdot y}{(c'-d')\cdot y}(d'-a') +
\frac{(a'-d')\cdot y}{(c'-d')\cdot y}(c'-a')$,

\ind so by (2) and (9) $(e'-a')\cdot x = 0$, (13)

\ind and we also have $(e'-a')\cdot y = 0$,

\ind so by theorem~0.55(v) $((e'-a')\times(b'-a')) \cdot x = ((b'-a') \times
x)\cdot (e'-a') = -y\cdot (e'-a') = 0$.

\ind By theorem~0.55(vii) and (13) and (1)
$$ ((e'-a')\times(b'-a')) \times x
= ((e'-a')\cdot x)(b'-a') - ((b'-a')\cdot x)(e'-a') = \0, $$

\ind so by theorem~0.55(x)
$$ \norm{(e'-a')\times(b'-a')}^2 \norm x^2
= (((e'-a')\times(b'-a')) \cdot x)^2 + \norm{((e'-a')\times(b'-a')) \times x}^2
= 0 $$

\ind so by (6) $\norm{(e'-a')\times(b'-a')}^2 = 0$,

\ind so $(e'-a')\times(b'-a') = \0$,

\ind so by theorem~0.55(iii) $e'-a' \propto b'-a'$,

\ind so $e' \in a'b'$. (14)

\ind Now, by (12) and theorem~0.48(v), $c'-d' \apart \0$, so $c' \apart d'$.

\ind Also $d'-e' = \frac{(a'-d')\cdot y}{(c'-d')\cdot y} (d'-c')$
and $e'-c' = \frac{(c'-a')\cdot y}{(c'-d')\cdot y} (d'-c')$,

\ind so $e'-c' = \frac{(c'-a')\cdot y}{(a'-d')\cdot y} (d'-e')$,

\ind where, by (10) and (11), $\frac{(c'-a')\cdot y}{(a'-d')\cdot y} > 0$,

\ind so $d'-e' \apart \0$ and $d'-e' \isosense e'-c'$,

\ind so $\B(d',e',c')$.~(15)

\ind Next,
$$\kern-10pt\eqqalign{}{
\norm{c'-a'}^2
&= \bignorm{\frac{(c-a)\cdot(b-a)}{\norm{b-a}^2}(b'-a')}^2 +
\bignorm{\frac{\norm{(c-a)\times(b-a)}}{\norm{b-a}\norm y}y}^2
&\text{by (8) and (3)}\cr
&= \frac{((c-a)\cdot(b-a))^2}{\norm{b-a}^2} +
\frac{\norm{(c-a)\times(b-a)}^2}{\norm{b-a}^2}
&\hskip-51pt\text{since $\norm{b-a}^2=\norm{b'-a'}^2$}\cr
&= \norm{c-a}^2
&\hskip-51pt\text{by theorem~0.55(x)}\cr
}$$

\ind i.e., $\C ac$. (16)

\ind Similarly, from (8),
$c'-b' = \frac{(b-c)\cdot(b-a)}{\norm{b-a}^2}(a'-b') +
\frac{\norm{(c-a)\times(b-a)}}{\norm{b-a}\norm y}y$

\ind and $(c-a)\times(b-a) = (c-b)\times(b-a) + (b-a)\times(b-a) =
(c-b)\times(b-a)$,

\ind so
$$\kern-6pt\eqqalign{}{
\norm{c'-b'}^2
&= \bignorm{\frac{(b-c)\cdot(b-a)}{\norm{b-a}^2}(a'-b')}^2 +
\bignorm{\frac{\norm{(c-a)\times(b-a)}}{\norm{b-a}\norm y}y}^2
&\text{by (3)}\cr
&= \frac{((b-c)\cdot(b-a))^2}{\norm{b-a}^2} +
\frac{\norm{(c-b)\times(b-a)}^2}{\norm{b-a}^2}
&\hskip-55pt\text{since $\norm{b-a}^2=\norm{b'-a'}^2$}\cr
&= \norm{c-b}^2
&\hskip-55pt\text{by theorem~0.55(x)}\cr
}$$

\ind i.e., $\C bc$. (17)

\ind By (14), (15), (16) and (17), $\exists e',c'\ (e' \in a'b' \and
\B(d',e',c') \and \C ac \and \C bc)$.

This shows that $\forall^\text{cl}a,b,c\ \forall^\text{cl}a',b',d'\ (\C ab \imp
\exists e',c'\ (e' \in a'b' \and \B(d',e',c') \and \C ac \and \C bc))$.

\medbreak

\i{Axiom 4.6.}

Consider any points $a,b,c,d,e$ such that $a \apart b$ and $\apart\!(c,d,e)$.

\ind By axiom~4.3 $\seg ae \incong \seg ac;\seg ad \OR e \out cd$.

\ind Suppose $e \out cd$.

\iind Define triples $p \equiv b-a\apart\0$ and $q \equiv c \times d + d
\times e + e \times c$.

\iind Now $e-c \propapart d-c$, so by theorem~0.61(i) $q \apart \0$.

\iind Since $a \apart b$, we have $p\cdot(b-a) = \norm{b-a}^2 \apart 0$,

\iind so $p\cdot(b-e) \apart 0 \OR p\cdot(e-a) \apart 0$.

\iind Suppose $p\cdot(b-e) \apart 0$.

\iiind Then by theorem~0.42(iii) $(p\cdot(b-e))q \apart \0$.

\iiind By theorem~0.55(vii) $(p\times q)\times(b-e) = (p\cdot(b-e))q -
(q\cdot(b-e))p$,

\iiind so $(p\times q)\times(b-e) \apart \0 \OR (q\cdot(b-e))p \apart \0$,

\iiind so by theorem~0.55(iv) and theorem~0.42(iii) $p\times q \apart \0 \OR
q\cdot(b-e) \apart 0$,

\iiind so by theorem~0.55(ii) $q \propapart p \OR q\cdot b \apart q\cdot e =
(c\times d)\cdot e$,

\iiind so by theorem~0.61(iii) $q \propapart p \OR b \out ecd$,

\iiind and since $q = c \times d + d \times e + e \times c = (c-e) \times
(d-e)$ theorem~0.55(viii) gives $(c-e)\cdot p\apart 0 \OR (d-e)\cdot p\apart 0
\OR b,e,c,d \text{ contraplanar}$.

\iiind Suppose $(c-e)\cdot p \apart 0$.

\iiiind Then $\norm{c-a}^2 - \norm{c-b}^2 + \norm{e-b}^2 - \norm{e-a}^2
= (b-a)\cdot(2c-a-b) - (b-a)\cdot(2e-a-b)$

\iiiind $= 2p\cdot(c-e) \apart 0$,

\iiiind so $\norm{c-a}^2 - \norm{e-a}^2 \apart 0 \OR \norm{e-b}^2 - \norm{c-b}^2
\apart 0$,

\iiiind so $\norm{e-a}^2 \apart \norm{c-a}^2 \OR \norm{c-b}^2 \apart
\norm{e-b}^2$,

\iiiind so $\seg ae \incong \seg ac \OR \seg bc \incong \seg be$.

\iiind This shows that $(c-e)\cdot p \apart 0 \imp \seg ae \incong \seg ac \OR
\seg bc \incong \seg be$.

\iiind Similarly, $(d-e)\cdot p \apart 0 \imp \seg ae \incong \seg ad \OR
\seg bd \incong \seg be$.

\iiind Combining the three cases, $\seg ae \incong \seg ac;\seg ad \OR \seg be
\incong \seg bc;\seg bd \OR b,e,c,d \text{ contraplanar}$.

\iind This shows that $p\cdot(b-e) \apart 0 \imp
\seg ae \incong \seg ac;\seg ad \OR \seg be \incong \seg bc;\seg bd \OR
b,e,c,d \text{ contraplanar}$.

\iind Similarly, $p\cdot(e-a) \apart 0 \imp
\seg ae \incong \seg ac;\seg ad \OR \seg be \incong \seg bc;\seg bd \OR
a,e,c,d \text{ contraplanar}$.

\iind Combining the two cases, $\seg ae \incong \seg ac;\seg ad \OR
\seg be \incong \seg bc;\seg bd \OR a,e,c,d \text{ contraplanar} \OR b,e,c,d
\text{ contraplanar}$.

\ind This shows that $e \out cd \imp \seg ae \incong \seg ac;\seg ad \OR
\seg be \incong \seg bc;\seg bd \OR a,e,c,d \text{ contraplanar} \OR $

\ind $b,e,c,d \text{ contraplanar}$.

\ind Combining the two cases, $\seg ae \incong \seg ac;\seg ad \OR
\seg be \incong \seg bc;\seg bd \OR a,e,c,d \text{ contraplanar} \OR b,e,c,d
\text{ contraplanar}$.

This shows that $\forall^\# a,b\ \forall^\# c,d,e\ (\seg ae \incong \seg ac;\seg
ad \OR \seg be \incong \seg bc;\seg bd \OR a,c,d,e\text{ contraplanar} \OR
b,c,d,e\text{ contraplanar})$.

\medbreak

\i{Axiom 4.7.}

Consider any points $a,b,c,d,a',b',c',d'$ such that $\B(a,b,c)$ and
$\B(a',b',c')$ and $\s ad$.

\ind Then $a-b \isosense b-c$ and $a'-b' \isosense b'-c'$ and $\norm{d-a}^2 <
\norm{d'-a'}^2$,

\ind so by theorem~0.48(xi) $a-b \propto b-c$ and $(a-b)\cdot(b-c) > 0$ and
$a'-b' \propto a'-b'$.

\ind Note that $\forall e\ \norm{d-e}^2 = \norm{(d-b)-(e-b)}^2 = \norm{d-b}^2 -
2(d-b)\cdot(e-b) + \norm{e-b}^2$

\ind and similarly $\forall e'\ \norm{d'-e'}^2 = \norm{d'-b'}^2 -
2(d'-b')\cdot(e'-b') + \norm{e'-b'}^2$ .~(1)

\ind Taking $e$ as $a$ and $e'$ as $a'$ in (1) gives $\norm{d-b}^2 <
\norm{d'-b'}^2 \OR \newline
2(d-b)\cdot(a-b) > 2(d'-b')\cdot(a'-b') \OR \norm{a-b}^2 < \norm{a'-b'}^2$.~(2)

\ind Suppose $2(d-b)\cdot(a-b) > 2(d'-b')\cdot(a'-b')$.

\iind Then $((d-b)\cdot(a-b))((a-b)\cdot(b-c)) >
((d'-b')\cdot(a'-b'))((a-b)\cdot(b-c))$,

\iind so $((d-b)\cdot(a-b))((a-b)\cdot(b-c))
> ((d'-b')\cdot(a'-b'))((a'-b')\cdot(b'-c'))$

\iind $\OR (a-b)\cdot(b-c) \apart (a'-b')\cdot(b'-c')$.~(3)

\iind Suppose $((d-b)\cdot(a-b))((a-b)\cdot(b-c)) >
((d'-b')\cdot(a'-b'))((a'-b')\cdot(b'-c'))$.

\iiind By theorem~0.50 $((d-b)\cdot(b-c))((a-b)\cdot(a-b)) >
((d'-b')\cdot(b'-c'))((a'-b')\cdot(a'-b'))$,

\iiind so $((d-b)\cdot(b-c))\norm{a-b}^2 > ((d'-b')\cdot(b'-c'))\norm{a'-b'}^2$

\iiind so $(d-b)\cdot(b-c) > (d'-b')\cdot(b'-c') \OR \norm{a-b}^2 \apart
\norm{a'-b'}^2$,

\iiind so $2(d-b)\cdot(c-b) < 2(d'-b')\cdot(c'-b') \OR \I ab$.~(4)

\iiind Suppose $2(d-b)\cdot(c-b) < 2(d'-b')\cdot(c'-b')$.

\iiiind Taking $e$ as $c$ and $e'$ as $c'$ in (1) gives $\norm{d-c}^2 >
\norm{d'-c'}^2 \OR \norm{d-b}^2 < \norm{d'-b'}^2 \OR \norm{c-b}^2 <
\norm{c'-b'}^2$,

\iiiind so $\l cd \OR \s bd \OR \s bc$.

\iiind This shows that $2(d-b)\cdot(c-b) < 2(d'-b')\cdot(c'-b') \imp
\l cd \OR \s bd \OR \s bc$.~(5)

\iiind By (4) and (5), $\I ab \OR \s bc \OR \s bd \OR \l cd$.

\iind This shows that $((d-b)\cdot(a-b))((a-b)\cdot(b-c)) >
((d'-b')\cdot(a'-b'))((a'-b')\cdot(b'-c')) \imp \I ab \OR \s bc \OR \s bd \OR \l
cd$.~(6)

\iind Suppose $(a-b)\cdot(b-c) \apart (a'-b')\cdot(b'-c')$.

\iiind By theorem~0.63(ii) $\norm{a-b}\norm{b-c} \apart
\norm{a'-b'}\norm{b'-c'}$,

\iiind so $\norm{a-b} \apart \norm{a'-b'} \OR \norm{b-c} \apart \norm{b'-c'}$,

\iiind so $\norm{a-b}^2 \apart \norm{a'-b'}^2 \OR \norm{b-c}^2 \apart
\norm{b'-c'}^2$,

\iiind so $\I ab \OR \I bc$.

\iind This shows that $(a-b)\cdot(b-c) \apart (a'-b')\cdot(b'-c') \imp \I ab
\OR \I bc$.~(7)

\iind By (3), (6) and (7), $\I ab \OR \I bc \OR \s bd \OR \l cd$.

\ind This shows that $2(d-b)\cdot(a-b) > 2(d'-b')\cdot(a'-b') \imp
\I ab \OR \I bc \OR \s bd \OR \l cd$.~(8)

\ind By (2) and (8), $\I ab \OR \I bc \OR \s bd \OR \l cd$.

This shows that $\forall a,b,c,d,a',b',c',d'\ (\B(a,b,c) \and \B(a',b',c') \and
\s ad \imp \I ab \OR \I bc \OR \s bd \OR \l cd)$.

\medbreak

This completes the proof that $\IOCG(\Cal R)$ is an incidence-order-congruence
geometry. \qed }

\theorem 4.141. In $\IOCG(\Cal R)$,

\item{(i)} Any angle $\angle abc$ is right iff $(a-b)\cdot(c-b)=0$

\item{(ii)} $\forall^\# a,b\ \forall^\# c,d\ \forall e\ (ab \perp_e cd \iff
e \in ab,cd \and (b-a)\cdot(d-c)=0)$

\item{(iii)} $\forall P\ \forall l\equiv(a,b)\ (P \perp l \iff (P_1,P_2,P_3)
\propto b-a)$

\indentedlayout{

\proof

(i)

Consider any angle $\angle abc$.

\ind Thus $a,c \apart b$.

\ind Choose a point $a^* \equiv 2b-a$.

\ind Then $\0 \apart a-b = b-a^*$,

\ind so $a-b \isosense b-a^*$,

\ind so $\B(a,b,a^*)$.

\ind Choose points $d \equiv \frac12(b+a)$ and $d^* \equiv \frac12(b+a^*)$ and
$e \equiv \frac12(b+c)$.

\ind Then $b-d = d-a = \frac12(b-a) \apart \0$ and $b-d^* = d^*-a^* =
\frac12(b-a^*) \apart \0$ and $b-e = e-c = \frac12(b-c) \apart \0$,

\ind so $b-d \isosense d-a$ and $b-d^* \isosense d^*-a^*$ and $b-e \isosense
e-c$,

\ind so $\B(b,d,a)$ and $\B(b,d^*,a^*)$ and $\B(b,e,c)$.

\ind Also $d-b = \frac12(a-b) = \frac12(b-a^*) = b-d^*$,

\ind so $\norm{d-b}^2 = \norm{d^*-b}^2$,

\ind so $\seg bd \cong \seg b{d^*}$.

\ind Then, since $d^*-d = \frac12(a^*-a) = -(a-b)$ and $2e-d-d^* = 2e-2b =
c-b$,
$$\eqalign{
\angle abc \isright
&\iff \angle abc \cong \angle{a^*}bc \cr
&\iff \seg de \cong \seg{d^*}e \cr
&\iff \norm{e-d}^2 = \norm{e-d^*}^2 \cr
&\iff (d^*-d)\cdot(2e-d-d^*) = 0 \cr
&\iff (a-b)\cdot(c-b) = 0.
}$$

This shows that any angle $\angle abc$ is right iff $(a-b)\cdot(c-b)=0$.

\medbreak

(ii)

Consider any points $a,b,c,d,e$ such that $a \apart b$ and $c \apart d$.

\ind Suppose $ab \perp_e cd$.

\iind Then $e \in ab = (a,b)$, so $a-e \propto e-a \propto b-a$,

\iind and $e \in cd = (c,d)$, so $c-e \propto e-c \propto d-c$.

\iind Since $a \apart b$, we have $a \apart e \OR e \apart b$.

\iind Since $c \apart d$, we have $c \apart e \OR e \apart d$.

\iind Suppose $a,c \apart e$.

\iiind Then $\angle aec$ is right,

\iiind so by part~(i) $(a-e)\cdot(c-e) = 0$.

\iiind so by theorem~0.49(vi) $(b-a)\cdot(c-e) = 0$, and so
$(b-a)\cdot(d-c) = 0$.

\iind This shows that $a,c \apart e \imp (b-a)\cdot(d-c) = 0$.

\iind Similarly $a,d \apart e \imp (b-a)\cdot(d-c) = 0$ and
$b,c \apart e \imp (b-a)\cdot(d-c) = 0$ and $b,d \apart e \imp (b-a)\cdot(d-c) =
0$.

\iind Thus in each case $(b-a)\cdot(d-c) = 0$.

\ind This shows that $ab \perp_e cd \imp e \in ab,cd \and (b-a)\cdot(d-c)=0$.

\ind Conversely suppose $e \in ab,cd$ and $(b-a)\cdot(d-c)=0$.

\iind Since $a \apart b$, we have $a \apart e \OR e \apart b$.

\iind Since $c \apart d$, we have $c \apart e \OR e \apart d$.

\iind Suppose $a,c \apart e$.

\iiind Then $a-e \propto e-a \propto b-a$ and $c-e \propto e-c
\propto d-c$,

\iiind so by theorem~0.49(vi) $(a-e)\cdot(d-c)=0$, and so $(a-e)\cdot(c-e)=0$,

\iiind so by part~(i) $\angle aec$ is right,

\iiind so $ab \perp_e cd$.

\iind This shows that $a,c \apart e \imp ab \perp_e cd$.

\iind Similarly $a,d \apart e \imp ab \perp_e cd$ and
$b,c \apart e \imp ab \perp_e cd$ and $b,d \apart e \imp ab \perp_e cd$.

\iind Thus in each case $ab \perp_e cd$.

\ind This shows that $e \in ab,cd \and (b-a)\cdot(d-c)=0 \imp ab \perp_e cd$.

This shows that $\forall^\# a,b\ \forall^\# c,d\ \forall e\ (ab \perp_e cd \iff
e \in ab,cd \and (b-a)\cdot(d-c)=0)$.

\medbreak

(iii)

Consider any plane $P$ and any line $l\equiv(a,b)$.

\ind Define the triple $p \equiv (P_1,P_2,P_3) \apart \0$.

\ind Suppose $P \perp l$.

\iind Choose the point $d$ such that $P \perp_d l$.

\iind Consider any triple $z$ such that $p \cdot z = 0$.

\iiind Suppose $z \apart \0$.

\iiiind Then $p\cdot(d+z) = p\cdot d + p\cdot z = P_4$,

\iiiind so $d+z \in P$ and $d+z \apart d$.

\iiiind Since $a \apart b$, we have $a \apart d \OR d \apart b$,

\iiiind so choose a point $c$ as $a$ or $b$, such that $c \apart d$.

\iiiind Since $P \perp_d l$, $\angle cd(d+z)$ is right, so by part~(i)
$(c-d)\cdot z = 0$.

\iiiind Also, since $c,d\in l$, $c-a,d-a \propto b-a$, so $c-d \propto b-a$,

\iiiind so by theorem~0.49(vi) $(b-a) \cdot z = 0$.

\iiind This shows that $z \apart \0 \imp (b-a) \cdot z = 0$.

\iiind And of course $z = \0 \imp (b-a) \cdot z = 0$.

\iiind Hence by theorem~0.1 $(b-a) \cdot z = 0$.

\iind This shows that $\forall z\ (p \cdot z = 0 \imp (b-a) \cdot z = 0)$.

\iind Hence by theorem~0.49(vi) $p \propto b-a$.

\ind This shows that $P \perp l \imp p \propto b-a$.

\ind Conversely suppose $p \propto b-a$.

\iind By theorem~0.49(i) $p\cdot(b-a) \apart 0$.

\iind Choose a point $d \equiv \frac{p\cdot b - P_4}{p\cdot(b-a)} a -
\frac{p\cdot a - P_4}{p\cdot(b-a)} b$.

\iind Then $d-a = \frac{p\cdot a - P_4}{p\cdot(b-a)} (a-b) \propto b-a$,

\iind so $d \in l$.

\iind Also $p\cdot d = \frac{p\cdot b - P_4}{p\cdot(b-a)}(p\cdot a) -
\frac{p\cdot a - P_4}{p\cdot(b-a)}(p\cdot b) = P_4$,

\iind so $d \in P$.

\iind Consider any points $c \from P$ and $e\from l$ such that $c,e \apart d$.

\iiind Now, $p\cdot c = P_4$ and $p\cdot d = P_4$,

\iiind so $p\cdot(c-d) = 0$.

\iiind Since $d,e \in l$, we have $d-a, e-a \propto b-a$,

\iiind so $p \propto b-a \propto e-d$,

\iiind so by theorem~0.49(vi) $(c-d)\cdot(e-d) = 0$,

\iiind so by part~(i) $\angle cde$ is right.

\iind This shows that $\forall c\from P\ \forall e\from l\ (c,e \apart d \imp
\angle cde \isright)$,

\iind so $P \perp_d l$, so $P \perp l$.

\ind This shows that $p \propto b-a \imp P \perp l$.

This shows that $\forall P\ \forall l\equiv(a,b)\ (P \perp l \iff (P_1,P_2,P_3)
\propto b-a)$. \qed }

\theorem 4.142. Weak counterexample to
$\forall l\ \forall a\ \exists m\ (a \in m \and m \perp l)$.

\indentedlayout{

\proof

Consider the triple model $\IOCG(\Cal R)$.

I shall show that $\forall l\ \forall a\ \exists m\ (a \in m \and m \perp l)$
implies $\forall t:\R\ (t \le 0 \OR t \ge 0)$, where $\R$ is the underlying set
of the substantial ordered field $\Cal R$.

Suppose that $\forall l\ \forall a\ \exists m\ (a \in m \and m \perp l)$.

\ind Choose the line $l \equiv ((0,0,0),(1,0,0))$.

\ind Consider any pair $x:\R^2$.

\iind Choose the point $a \equiv (0,x_1,x_2)$.

\iind By hypothesis choose a line $m\equiv(b,c)$ such that $a \in m$ and $m
\perp l$.

\iind Choose the point $d$ such that $m \perp_d l$.

\iind Since $d \in l$, $d-(0,0,0) \propto (1,0,0)-(0,0,0)$, i.e., $d \propto
(1,0,0)$,

\iind so $d_2,d_3=0$.

\iind Since $m \perp_d l$, where $m=bc$ and $l=(0,0,0)(1,0,0)$,
theorem~4.141(ii) gives $(c-b)\cdot((1,0,0)-(0,0,0)) = 0$,

\iind so $c_1-b_1=0$.

\iind Since $a,d \in m$, $a-b \propto c-b$ and $d-b \propto c-b$,

\iind so $(-d_1,x_1,x_2) = a-d \propto c-b$.

\iind Define a pair $y \equiv \bigl((c_2-b_2)/\norm{c-b},
(c_3-b_3)/\norm{c-b}\bigr)$.

\iind Then $\norm y^2=1$ and $(x_1,x_2) \propto(c_2-b_2,c_3-b_3) \propto
(y_1,y_2)$.

\iind Thus $\exists y:\R^2\ (\norm y^2=1 \and x \propto y)$.

\ind This shows that $\forall x:\R^2\ \exists y:\R^2\ (\norm y^2=1 \and
x \propto y)$,

\ind and hence, by the weak counterexample theorem~0.64(i),
$\forall t:\R\ (t \le 0 \OR t \ge 0)$.

This shows that $\forall l\ \forall a\ \exists m\ (a \in m \and m \perp l) \imp
\forall t:\R\ (t \le 0 \OR t \ge 0)$. \qed }

\theorem 4.143. $(a,b_1,b_2,b_3)$ is an orthonormal coordinate frame for
$\IOCG(\Cal R)$, where $a \equiv (0,0,0)$ and $b_1 \equiv (1,0,0)$ and $b_2
\equiv (0,1,0)$ and $b_3 \equiv (0,0,1)$.

\indentedlayout{

\proof

It is immediate that $a \apart b_1,b_2,b_3$.

Also $(b_1-a)\cdot(b_2-a) = 0$, so by theorem~4.141(ii) $ab_1 \perp_a ab_2$,

and similarly $ab_1 \perp_a ab_3$ and $ab_2 \perp_a ab_3$.

It is immediate that $\seg a{b_1} \cong \seg a{b_2} \cong \seg a{b_3}$. \qed }

\bigbreak\f
For any positive line segment $A\equiv \seg ab$, define $\norm A \equiv
\norm{b-a}$.

\theorem 4.144. In $\IOCG(\Cal R)$,

\item{(i)} $\forall A,B\ (A \shorter B \iff \norm A < \norm B)$

\item{(ii)} $\forall A,B\ \norm{A+B} = \norm A + \norm B$

\item{(iii)} $\forall A\ \forall n\from\Z^+\ \norm{n \cdot A} = \rat n \norm A$

\medskip\f
where $\rat n$ is the real number corresponding to the rational number $n$, and
the variables $A,B$ range over positive line segments.

\indentedlayout{

\proof

(i) By definition, $\forall A,B\ (A \shorter B \iff \norm A^2 < \norm B^2 \iff
\norm A < \norm B)$.

\medbreak

(ii)

Consider any positive line segments $A \equiv \seg ab$ and $B \equiv \seg cd$.

\ind $A+B$ is defined as the line segment $\seg ae$, where $e$ is the point
such that $\B(a,b,e)$ and $\seg cd \cong \seg be$.

\ind Then $a-b \isosense b-e$,

\ind so by theorem~0.48(xi) $a-b \propto b-e$ and $(a-b)\cdot(b-e) > 0$,

\ind so $b-a \propto e-b$ and $(b-a)\cdot(e-b) > 0$.

\ind Also $\norm{d-c}^2 = \norm{e-b}^2$, so $\norm{d-c} = \norm{e-b}$.

\ind Then since $b-a,e-b,e-a \apart \0$ theorem~0.51(viii$'$) gives
$\norm{e-a} = \norm{b-a} + \norm{e-b}$,

\ind so $\norm{A+B} \equiv \norm{e-a}
= \norm{b-a} + \norm{e-b} = \norm{b-a} + \norm{d-c} \equiv \norm A + \norm B$.

This shows that $\forall A,B\ \norm{A+B} = \norm A + \norm B$.

\medbreak

(iii) follows immediately from part~(ii) by induction. \qed }

\newpage

\ifx\globalsisloaded\relax\else
\let\globalsisloaded=\relax\fi

\def\runninghead{\S5: Euclidean incidence-order-congruence geometries}

\head{Chapter 5: Euclidean Incidence-Order-Congruence Geometries}

\bigbreak\f
\S5.1. The axioms of parallels

\f
\S5.2. Consequences of the axioms of parallels

\f
\S5.3. Points lying on a circle

\f
\S5.4. Orthogonal and orthonormal coordinate frames

\f
\S5.5. Relation between vectors and congruence

\f
\S5.6. Similarity of triangles and proportion

\f
\S5.7. Pascal's theorem

\f
\S5.8. The Euclidean length-measurement function

\f
\S5.9. Inner products and Pythagoras' theorem

\f
\S5.10. Cells and polygons

\f
\S5.11. Triple models

\subhead{5.1. The axioms of parallels}
This chapter adds the parallel axioms~3.1,3.2 of chapter~3 to the
incidence-order-congruence geometry of chapter~4.

We shall set up all the usual apparatus of metric geometry, such as inner
products of vectors, Pythagoras' theorem, measurement of length, and measurement
of area of polygons (although the theory of measurement of area is in an
admittedly incomplete form). All this depends on Pascal's theorem, which shows
that the directed vector ratios form a field, rather than merely a division
algebra.

Before we do this, however, in this section we show two things:

\smallskip

\item{(i)} that the one of the parallel axioms, axiom~3.1, is a consequence of
the incidence, order and congruence axioms (and so spherical geometry is
excluded);

\item{(ii)} that Euclid's and Playfair's versions of axiom~3.2 are
equivalent.

\medskip\f
In this section consider an arbitrary incidence-order-congruence geometry,
$\iocgeom{}$. All the theorems of chapters 1, 2 and 4 hold.

\theorem 5.1.

\item{(i)} $\forall P\ \forall l,m,n\liesin P\ \forall a\from l,n\ \forall
b\from m,n\ \forall c\from l\ \forall d\from m\ (a \apart b \and c
\simapart_{nP} d \imp \newline (\exists e\from l,m\ e \sim_{nP} c \imp \angle
bac \smaller \angle abd))$

\item{(ii)} $\forall P\ \forall l,m,n\liesin P\ \forall a\from l,n\ \forall
b\from m,n\ \forall c\from l\ \forall d\from m\ (a \apart b \and c
\simapart_{nP} d \imp (l \meets m \imp \angle bac \incong \angle abd))$

\indentedlayout{

\proof

(i)

Consider any plane $P$, any lines $l,m,n \liesin P$, and any points $a\from l,n$
and $b\from m,n$ and $c\from l$ and $d\from m$ such that $a \apart b$ and $c
\simapart_{nP} d$.

\ind Then $c,d \out n$,

\ind so $l,m \apart n$,

\ind so $l \meets_a n$ and $m \meets_b n$,

\ind so $a \out m$.

\ind Suppose $\exists e\from l,m\ e \sim_{nP} c$.

\iind Choose such a point $e$.

\iind Then $e \in P$ and $e \apart a$,

\iind so $e \out n$.

\iind Choose a point $a^*$ such that $\B(a^*,b,a)$.

\iind By theorem~2.23(vi) $e \sim_a c$,

\iind and, since $e \sim_{nP} c \simapart_{nP} d$, theorem~2.17(xiii) gives
$\B(e,b,d)$.

\iind So
$$\eqqalign\quad{
\angle bac &= \angle{a^*}ae &\text{since $\B(a^*,b,a)$ and $e \sim_a c$}\cr
&\smaller \angle{a^*}be &\text{by theorem~4.33(ii)}\cr
&\cong \angle abd &\text{by theorem~4.32(i) (opposite angles).}\cr
}$$

\ind This shows that $\exists e\from l,m\ e \sim_{nP} c \imp \angle bac \smaller
\angle abd$.

This shows that $\forall P\ \forall l,m,n\liesin P\ \forall a\from l,n\ \forall
b\from m,n\ \forall c\from l\ \forall d\from m\ (a \apart b \and c
\simapart_{nP} d \imp ({\exists e\from l,m\ e \sim_{nP} c} \imp \angle bac
\smaller \angle abd))$.

\medbreak

(ii)

Consider any plane $P$, any lines $l,m,n \liesin P$, and any points $a\from l,n$
and $b\from m,n$ and $c\from l$ and $d\from m$ such that $a \apart b$ and $c
\simapart_{nP} d$.

\ind As in part~(i), $c,d \out n$,

\ind so $l,m \apart n$,

\ind so $l \meets_a n$ and $m \meets_b n$,

\ind so $a \out m$.

\ind Suppose $l \meets m$.

\iind Choose the point $e$ such that $l \meets_e m$.

\iind Then $e \in P$ and $e \apart a$,

\iind so $e \out n$,

\iind so $e \sim_{nP} c \OR e \sim_{nP} d$,

\iind so by part~(i) $\angle bac \smaller \angle abd \OR \angle abd \smaller
\angle bac$,

\iind i.e., $\angle bac \incong \angle abd$.

\ind This shows that $l \meets m \imp \angle bac \incong \angle abd$.

This shows that $\forall P\ \forall l,m,n\liesin P\ \forall a\from l,n\ \forall
b\from m,n\ \forall c\from l\ \forall d\from m\ (a \apart b \and c
\simapart_{nP} d \imp ({l \meets m} \imp \angle bac \incong \angle abd))$. \qed
}

\theorem 5.2.

\item{(i)} $\forall^\text{cl} a,b,c\ \exists d\ (c \simapart_{ab,abc} d \and
\angle bac \cong \angle abd)$

\item{(ii)} Axiom~3.1 holds.

\indentedlayout{

\proof

(i)

Consider any contralinear points $a,b,c$.

\ind Choose a point $a^*$ such that $\B(b,a^*,a)$,

\ind and by theorem~4.3(iv) choose the point $b^*$ such that $a \sim_b b^*$ and
$\seg a{a^*} \cong \seg b{b^*}$.

\ind Then $b^* \apart b$ and $a^*,b^* \in ab$.

\ind Now $c \out ab=aa^*=bb^*$, so $a,a^*,c$ and $b,b^*,c$ are contralinear.

\ind By axiom~4.5 choose points $e,d$ such that $e \in ab$ and $\B(c,e,d)$ and
$\seg ac \cong \seg bd$ and $\seg{a^*}c \cong \seg{b^*}d$.

\ind Then $\triangle{a^*}ac \cong \triangle{b^*}bd$,

\ind and $b \apart d$ and $d \in ce \liesin abc$.

\ind Since $c \out ab$ and $e \in ab$, theorem~2.17(viii) gives
$c \simapart_{ab,abc} d$.

\ind By theorem~4.24(ii) (side-side-side) $\angle{a^*}ac \cong \angle{b^*}bd$.

\ind Since $a^* \sim_a b$ and $a \sim_b b^*$, this may be rewritten
$\angle bac \cong \angle abd$.

\ind Thus $\exists d\ (c \simapart_{ab,abc} d \and \angle bac \cong \angle
abd)$.

This shows that $\forall^\text{cl} a,b,c\ \exists d\ (c \simapart_{ab,abc} d
\and \angle bac \cong \angle abd)$.

\medbreak

(ii)

Consider any line $l$ and any point $b \out l$.

\ind Choose separate points $a,c\from l$.

\ind Thus the points $a,b,c$ are contralinear.

\ind Now $a \apart b$, so choose a line $n \equiv ab$.

\ind By part~(i) choose a point $d$ such that $c \simapart_{n,abc} d$ and
$\angle bac \cong \angle abd$.

\ind Then $d \in abc$ and $d \out n$, so $d \apart b$, so choose a line $m
\equiv bd$.

\ind Note that $l,m,n \liesin abc$.

\ind Since $b \out l$ and $b \in m$ we have $l \apart m$.

\ind By theorem~5.1(ii) $\NOT\, l \meets m$.

\ind So by theorem~2.33(iii) $l \parallel m$.

\ind So $\exists m\ (b \in m \and l \parallel m)$.

This shows that $\forall l\ \forall b\out l\ \exists m\ (b \in m \and l
\parallel m)$, i.e., axiom~3.1. \qed }

\theorem 5.3. The following are equivalent.

\item{(a)} Axiom~3.2

\item{(b)} $\forall P\ \forall l,m,n\liesin P\ \forall a\from l,n\ \forall
b\from m,n\ \forall c\from l\ \forall d\from m\ (a \apart b \and c
\simapart_{nP} d \imp (\angle bac \shorter \angle abd \imp {\exists e\from l,m\
e \sim_{nP} c}))$

\item{(c)} $\forall P\ \forall l,m,n\liesin P\ \forall a\from l,n\ \forall
b\from m,n\ \forall c\from l\ \forall d\from m\ (a \apart b \and c
\simapart_{nP} d \imp (\angle bac \incong \angle abd \imp l \meets m))$

\indentedlayout{

\proof

\under{(a) $\imp$ (c)}

Assume axiom~3.2.

\ind Consider any plane $P$, any lines $l,m,n\liesin P$, and any points
$a\from l,n$ and $b\from m,n$ and $c\from l$ and $d\from m$, such that $a \apart
b$ and $c \simapart_{nP} d$.

\iind Suppose $\angle bac \incong \angle abd$.

\iiind Then $c,d \out n$, so $a \apart c$ and $b \apart d$.

\iiind Note that $a,b,c,d \in P$ and $n=ab$ and $c \out n$,

\iiind so $a,b,c$ are contralinear, with $abc=P$.

\iiind By theorem~5.2(i) choose a point $d'$ such that $c \simapart_{nP} d'$ and
$\angle bac \cong \angle ab{d'}$.

\iiind Note that $d' \in P$ and $d' \out n$, so $d' \apart b$,

\iiind so choose a line $m' \equiv bd' \liesin P$.

\iiind Then $d \simapart_{nP} c \simapart_{nP} d'$ and $\angle abd \incong
\angle bac \cong \angle ab{d'}$,

\iiind so by theorem~4.30(iii) $bd \apart bd'$, i.e., $m \apart m'$.

\iiind But $b \in m,m'$, so $m \meets m'$,

\iiind so by axiom~3.2 $m \meets l \OR l \meets m'$.

\iiind Since $\angle bac \cong \angle ab{d'}$ theorem~5.1(ii) gives
$\NOT\, l \meets m'$.

\iiind So $l \meets m$.

\iind This shows that $\angle bac \incong \angle abd \imp l \meets m$.

\ind This shows condition~(c).

This shows that condition~(a) implies condition~(c).

\medbreak

\under{(c) $\imp$ (a)}

Assume condition~(c).

\ind Consider any plane $P$ and any lines $l,m,n\liesin P$ such that $l \meets
n$.

\iind Then $l \apart n$.

\iind Choose the point $a$ such that $l \meets_a n$.

\iind By theorem~2.33(v) $l \apart m \OR m \meets n$ and $l \meets m \OR m
\apart n$.

\iind Suppose $l \apart m$ and $m \apart n$.

\iiind By theorem~2.7(i) choose separate points $c_1,c_2,c_3\from m$.

\iiind Since $l \apart m$, we have $c_1;c_2 \out l$ and $c_1;c_3 \out l$ and
$c_2;c_3 \out l$.

\iiind Since $m \apart n$, we have $c_1;c_2 \out n$ and $c_1;c_3 \out n$ and
$c_2;c_3 \out n$.

\iiind So $c_1 \out l,n \OR c_2 \out l,n \OR c_3 \out l,n$.

\iiind Choose a point $c$ as one of $c_1,c_2,c_3$ such that $c \out l,n$.

\iiind Then $c \in m$.

\iiind Choose a point $b_1\from l$ such that $b_1 \apart a$, and a point $b_2$
such that $\B(b_1,b_2,a)$, and a point $b_3$ such that $\B(b_2,a,b_3)$, and a
point $b_4$ such that $\B(a,b_3,b_4)$.

\iiind Then $b_1,b_2,b_3,b_4 \in l \liesin P$ and $b_1,b_2,b_3,b_4 \apart a$,

\iiind so $b_1,b_2,b_3,b_4 \out n$.

\iiind Then by theorem~2.17(vii) $b_1 \sim_{nP} b_2 \simapart_{nP} b_3 \sim_{nP}
b_4$,

\iiind so $b_1,b_2 \simapart_{nP} c \OR b_3,b_4 \simapart_{nP} c$.

\iiind Moreover, since $l \apart m$, we have $b_1;b_2 \out m$ and $b_3;b_4 \out
m$.

\iiind So choose a point $b$ as one of $b_1,b_2,b_3,b_4$ such that $b
\simapart_{nP} c$ and $b \out m$.

\iiind Note that $b \in l$ and $b \apart a,c$.

\iiind Choose a point $d\from n$ such that $\B(b,d,c)$.

\iiind Choose a line $n_0 \equiv bc$.

\iiind Since $c \in n_0$ but $c \out l$, we have $n_0 \apart l$,

\iiind so $n_0 \meets_b l$,

\iiind so, since $d \in bc=n_0$, we have $d \out l=ab$,

\iiind so $a \out bd = n_0$.

\iiind Choose a point $e_1\from m$ such that $e_1 \apart c$, and a point $e_2$
such that $\B(e_1,c,e_2)$.

\iiind Then $e_2 \in e_1c = m$, so $e_1,e_2 \in P$.

\iiind Since $b \in n_0$ but $b \out m$, we have $n_0 \apart m$,

\iiind so $n_0 \meets_c m$,

\iiind so $e_1,e_2 \out n_0$,

\iiind so $e_1 \simapart_{n_0P} e_2$,

\iiind so $a \simapart_{n_0P} e_1;e_2$.

\iiind Choose a point $e$ as $e_1$ or $e_2$ such that $a \simapart_{n_0P} e$.

\iiind Then $e \in m$ and $e \apart c$.

\iiind Since $a \out n_0$, theorem~4.33(ii) gives $\angle cba \smaller \angle
cda$.

\iiind Also, since $\B(b,d,c)$, we have $\angle bce = \angle dce$,

\iiind so $\angle cba \smaller \angle bce \OR \angle dce \smaller \angle cda$,

\iiind so, by condition~(c), $l \meets m \OR m \meets n$.

\iind This shows that $l \apart m \and m \apart n \imp l \meets m \OR m \meets
n$.

\iind Hence in all cases $l \meets m \OR m \meets n$.

\ind This shows that $\forall P\ \forall l,m,n \liesin P\ (l \meets n \imp l
\meets m \OR m \meets n)$,

\ind which is axiom~3.2.

This shows that condition~(c) implies condition~(a).

\medbreak

\under{(b) $\imp$ (c)}

Assume condition~(b).

\ind Consider any plane $P$, any lines $l,m,n\liesin P$, any points $a\from l,n$
and $b\from m,n$ and $c\from l$ and $d\from m$ such that $a \apart b$ and $c
\simapart_{nP} d$.

\iind Now, $c \out n$,

\iind so $l \apart n$,

\iind so $l \meets_a n$,

\iind so $b \out l$,

\iind so $l \apart m$.

\iind Suppose $\angle bac \incong \angle abd$.

\iiind Then $\angle bac \smaller \angle abd \OR \angle abd \smaller \angle
bac$,

\iiind so by condition~(b) $\exists e\from l,m\ e \sim_{nP} c \OR
\exists e\from l,m\ e \sim_{nP} d$,

\iiind so $l \meets m$.

\iind This shows that $\angle bac \incong \angle abd \imp l \meets m$.

\ind This proves condition~(c).

This shows that condition~(b) implies condition~(c).

\medbreak

\under{(c) $\imp$ (b)}

Assume condition~(c).

\ind Consider any plane $P$, any lines $l,m,n\liesin P$, any points $a\from l,n$
and $b\from m,n$ and $c\from l$ and $d\from m$ such that $a \apart b$ and $c
\simapart_{nP} d$.

\iind Now, $c,d \out n$,

\iind so $l,m \apart n$,

\iind so $l \meets_a n$ and $m \meets_b n$,

\iind so $a \out m$.

\iind Suppose $\angle bac \smaller \angle abd$.

\iiind By condition~(c) $l \meets m$.

\iiind Choose the point $e$ such that $l \meets_e m$.

\iiind Then $e \in P$ and $e \apart a$,

\iiind so $e \out n$,

\iiind so $e \sim_{nP} c \OR e \sim_{nP} d$.

\iiind Suppose $e \sim_{nP} d$.

\iiiind Then by theorem~5.1(i) $\angle abd \smaller \angle bac$,

\iiiind contrary to hypothesis.

\iiind This refutes $e \sim_{nP} d$.

\iiind So $e \sim_{nP} c$,

\iiind so $\exists e\from l,m\ e \sim_{nP} c$.

\iind This shows that $\angle bac \smaller \angle abd \imp
\exists e\from l,m\ e \sim_{nP} c$.

\ind This proves condition~(b).

This shows that condition~(c) implies condition~(b).

\medbreak

Thus conditions~(a),(b),(c) are equivalent. \qed }

\subhead{5.2. Consequences of the axioms of parallels}
An incidence-order-congruence geometry, $\iocgeom{}$, is said to be
\i{Euclidean} iff the incidence geometry $\igeom{}$ is, i.e., iff axiom~3.2
holds. From now in this chapter assume that this is so. All the theorems of
chapters 1, 2, 3 and 4 hold.

\theorem 5.4.

\item{(i)} $\forall P\ \forall l,m,n\liesin P\ \forall a\from l,n\ \forall
b\from m,n\ \forall c\from l\ \forall d\from m\ (a \apart b \and c
\simapart_{nP} d \imp (l \parallel m \iff \angle bac \cong \angle abd))$

\item{(ii)} $\forall P\ \forall a,b,c,a',b',c' \from P\ (\T(a,b,a',b') \and c
\sim_{ab,P} c' \imp (ac \preparallel a'c' \iff \angle bac \cong
\angle{b'}{a'}{c'}))$

\item{(iii)} $\forall^\text{cl} a,b,c\ \forall a',c'\ (a \sim_b a' \and c
\sim_b c' \imp (ac \preparallel a'c' \iff \angle bac \cong \angle
b{a'}{c'}))$

\indentedlayout{

\proof

(i)

Consider any plane $P$, any lines $l,m,n \liesin P$, and any points $a \from
l,n$ and $b \from m,n$ and $c \from l$ and $d \from m$ such that $a \apart b$
and $c \simapart_{nP} d$.

\ind Then $c \out n=ab$,

\ind so $c \apart a$ and $b \out ac=l$,

\ind so, since $b \in m$, this gives $l \apart m$.

\ind By theorem~5.1(ii) and theorem~5.3, $\angle bac \incong \angle abd \iff l
\meets m$,

\ind so $l \parallel m \iff \angle bac \cong \angle abd$.

This shows that $\forall P\ \forall l,m,n\liesin P\ \forall a\from l,n\ \forall
b\from m,n\ \forall c\from l\ \forall d\from m\ (a \apart b \and c
\simapart_{nP} d \imp (l \parallel m \iff \angle bac \cong \angle abd))$.

\medbreak

(ii)

Consider any plane $P$ and any points $a,b,c,a',b',c' \from P$ such that
$\T(a,b,a',b')$ and $c \sim_{ab,P} c'$.

\ind Choose points $e,f$ such that $\B_4(e,a,b,f)$ and $\B_4(e,a',b',f)$.

\ind Define the line $n \equiv ef = ab = a'b'$.

\ind Then $n \liesin P$, so $e,f \in P$,

\ind and $c,c' \out n = af = a'f$, so $a \apart c$ and $a' \apart c'$ and $f
\out ac,a'c'$,

\ind so by axiom~3.1 choose a line $m$ such that $f \in m$ and $ac \parallel m$.

\ind By theorem~2.36(viii) $m \liesin P$.

\ind Since $f \out a'c'$ we also have $a'c' \apart m$.

\ind Choose a point $d_1 \in m$ such that $d_1 \apart f$, and a point $d_2$
such that $\B(d_1,f,d_2)$.

\ind Then $d_1,d_2 \in m \liesin P$ and $a \out m = fd_1 = fd_2$, so $d_1,d_2
\out af = n$,

\ind so $d_1 \simapart_{nP} d_2$,

\ind so choose a point $d$ as one of $d_1,d_2$ such that $d \simapart_{nP} c
\sim_{nP} c'$.

\ind Then
$$\eqqalign\quad{
\angle{a'}fd
&= \angle afd &\text{by theorem~2.62(iv), since $a \sim_f a'$}\cr
&\cong \angle fac &\text{by part~(i), since $ac \parallel m$}\cr
&= \angle bac &\text{by theorem~2.62(v), since $\B(a,b,f)$,}\cr
}$$

\ind and since $\B(a',b',f)$ theorem~2.62(v) gives $\angle f{a'}{c'}
= \angle{b'}{a'}{c'}$,

\ind so
$$\eqqalign\quad{
ac \preparallel a'c'
&\iff m \preparallel a'c'
&\text{by theorem~3.4(iii,iv), since $ac \parallel m$} \cr
&\iff m \parallel a'c' &\text{by theorem~3.4(iv), since $a'c' \apart m$} \cr
&\iff \angle{a'}fd \cong \angle f{a'}{c'} &\text{by part~(i)} \cr
&\iff \angle bac \cong \angle{b'}{a'}{c'}. &\cr
}$$

This shows that $\forall P\ \forall a,b,c,a',b',c' \from P\ (\T(a,b,a',b') \and
c \sim_{ab,P} c' \imp (ac \preparallel a'c' \iff \angle bac \cong
\angle{b'}{a'}{c'}))$.

\medbreak

(iii)

Consider any contralinear points $a,b,c$ and any points $a',c'$ such that $a
\sim_b a'$ and $c \sim_b c'$.

\ind Define the plane $P \equiv abc$.

\ind By theorem~2.27(ix,ii) $\T(b,a,b,a')$, so $\T(a,b,a',b)$.

\ind Also $a' \in ab \liesin P$ and $c' \in bc \liesin P$.

\ind Since $c \out ab$ and $c \sim_b c'$, theorem~2.23(vii) gives $c \sim_{ab,P}
c'$,

\ind so by part~(ii) $ac \preparallel a'c' \iff \angle bac \cong \angle
b{a'}{c'}$.

This shows that $\forall^\text{cl} a,b,c\ \forall a',c'\ (a \sim_b a' \and c
\sim_b c' \imp (ac \preparallel a'c' \iff \angle bac \cong \angle b{a'}{c'}))$.
\qed }

\theorem 5.5.

\item{(i)} $\forall P\ \forall l,m\ (P \perp l \and l \parallel m \imp
P \perp m)$

\item{(ii)} $\forall P\ \forall l,m,n\liesin P\ (l \perp m \and m \parallel n
\imp l \perp n)$

\item{(iii)} $\forall P,Q\ \forall l\ (P \parallel Q \and Q \perp l \imp P
\perp l)$

\indentedlayout{

\proof

(i)

Consider any plane $P$ and any lines $l,m$ such that $P \perp l$ and $l
\parallel m$.

\ind Since $l \parallel m$ choose a plane $Q$ such that $l,m \liesin Q$.

\ind Choose the point $a$ such that $P \perp_a l$.

\ind Then $P \meets_a l$.

\ind Choose a point $c \from l$ such that $c \apart a$.

\ind Then $c \out P$, but $c \in l \liesin Q$, so $P \apart Q$.

\ind Also, $a \in P$ and $a \in l \liesin Q$, so choose the line $n$ such that
$P \meets_n Q$.

\ind Since $l,m \liesin Q$ and $P \meets l$ and $l \parallel m$,
theorem~3.1(iv) gives $P \meets m$,

\ind so choose the point $b$ such that $P \meets_b m$.

\ind Since $l \parallel m$ we have $a \apart b$,

\ind and $a,b \in P,Q$, so $a,b \in n$.

\ind Choose a point $d_1 \from m$ such that $d_1 \apart b$.

\ind Choose a point $d_2$ such that $\B(d_1,b,d_2)$.

\ind Then $d_2 \in d_1b = m$,

\ind and so $d_1,d_2 \out P$,

\ind so $d_1 \simapart_P d_2$.

\ind Choose a point $d$ as $d_1$ or $d_2$, such that $c \simapart_P d$.

\ind Then $d \in m \liesin Q$ and $d \out P$, so $d \out n$,

\ind and by theorem~2.16(ii) $c \simapart_{nQ} d$.

\ind By theorem~5.4(i) $\angle bac \cong \angle abd$.

\ind Since $P \perp l$ the angle $\angle bac$ is right,

\ind so $\angle abd$ is right,

\ind so $n \perp_b m$.

\ind Since $P \perp l$ and $l \liesin Q$, we have $P \perp Q$,

\ind and since $P \meets_n Q$ this means $P \perp_n Q$,

\ind so, since $m \liesin Q$ and $n \perp_b m$, theorem~4.57(iv) gives $P
\perp_b m$,

\ind so $P \perp m$.

This shows that $\forall P\ \forall l,m\ (P \perp l \and l \parallel m \imp P
\perp m)$.

\medbreak

(ii)

Consider any plane $P$ and any lines $l,m,n\liesin P$ such that $l \perp m$ and
$m \parallel n$.

\ind Choose the point $a$ such that $l \perp_a m$.

\ind By theorem~4.50(ii) choose the plane $Q$ such that $Q \perp_a m$.

\ind By theorem~4.55(i) $l \liesin Q$.

\ind By part~(i) $Q \perp n$,

\ind so choose the point $b$ such that $Q \perp_b n$.

\ind Since $m \liesin P$ and $Q \perp m$, we have $P \perp Q$,

\ind so by theorem~4.57(i) $P \apart Q$,

\ind so, since $l \liesin P,Q$, this gives $P \meets_l Q$.

\ind Now, $b \in n \liesin P$ and $b \in Q$, so $b \in l$,

\ind so, since $l \liesin Q$ and $Q \perp_b n$, theorem~4.49(iv) gives
$l \perp_b n$,

\ind so $l \perp n$.

This shows that $\forall P\ \forall l,m,n\liesin P\ (l \perp m \and m \parallel
n \imp l \perp n)$.

\medbreak

(iii)

Consider any planes $P,Q$ and any line $l$ such that $P \parallel Q$ and $Q
\perp l$.

\ind By theorem~4.49(i) $l \liesout Q$.

\ind Choose the point $b$ such that $Q \perp_b l$.

\ind Then $Q \meets l$,

\ind so by theorem~3.1(v) $P \meets l \OR P \meets Q$;

\ind so since $P \parallel Q$ we have $P \meets l$.

\ind Choose the point $a$ such that $P \meets_a l$.

\ind Since $P \parallel Q$ we have $a \apart b$, so $l = ab$.

\ind Consider any point $c\from P$ such that $c \apart a$.

\iind Then $b \out P \contains ac$,

\iind so choose the plane $R \equiv acb$.

\iind Then $b \in R$ but $b \out P$, so $P \apart R$,

\iind but $ac \liesin P,R$, so $P \meets_{ac} R$.

\iind Also $a \in R$ but $a \out Q$, so $Q \apart R$,

\iind but $b \in Q,R$, so choose the line $m$ such that $Q \meets_m R$.

\iind Thus $b \in m \liesin Q$, so by theorem~4.49(iv) $m \perp_b l$.

\iind Also by theorem~2.36(vi) $ac \parallel m$.

\iind Hence since $ac,m,l \liesin R$ part~(ii) gives $ac \perp l$.

\iind Since $a \in ac,l$ theorem~4.49(iii) gives $ac \perp_a l$.

\ind This shows that $\forall c\from P\ (c \apart a \imp ac \perp_a l)$,

\ind so since $a \in P,l$ this gives $P \perp_a l$,

\ind so $P \perp l$.

This shows that $\forall P,Q\ \forall l\ (P \parallel Q \and Q \perp l \imp P
\perp l)$. \qed }

\theorem 5.6.

\item{(i)} $\forall P,Q\ \forall l,m\ (P \perp l \perp Q \perp m \imp P \perp
m)$

\item{(ii)} $\forall P\ \forall l,m,n,o\liesin P\ (l \perp m \perp n \perp o
\imp l \perp o)$

\item{(iii)} $\forall P,Q\ \forall l,m\ (P \perp l \perp m \perp Q \imp P
\perp Q)$

\indentedlayout{

\proof

(i)

(First we prove a special case of this result, in which $P \apart Q$.)

Consider any planes $P,Q$ and any lines $l,m$ such that $P \apart Q$ and $P
\perp l$ and $l \perp Q$ and $Q \perp m$.

\ind Since $Q \perp m$ theorem~4.49(ii) gives $Q \meets m$,

\ind so by theorem~3.1(v) $Q \meets P \OR P \meets m$.

\ind But, since $P \apart Q$ and $P,Q \perp l$, theorem~4.60(ii) gives $P
\parallel Q$, ruling out $Q \meets P$.

\ind So in fact $P \meets m$.

\ind Choose the point $a$ such that $P \meets_a m$.

\ind By theorem~4.50(ii) choose the plane $P'$ such that $P' \perp_a m$.

\ind Since $a \in P$ and $P \parallel Q$, theorem~2.30 gives $a \out Q$,

\ind but $a \in P'$, so $P' \apart Q$,

\ind so since $P',Q \perp m$ theorem~4.60(ii) gives $P' \parallel Q$,

\ind so, since $a \in P,P'$ and $P,P' \parallel Q$, theorem~3.3(iii) gives
$P = P'$,

\ind so $P \perp_a m$,

\ind i.e., $P \perp m$.

This shows that $\forall^\#P,Q\ \forall l,m\ (P \perp l \perp Q \perp m \imp P
\perp m)$. (1)

(Now consider the general case.)

Consider any planes $P,Q$ and any lines $l,m$ such that $P \perp l$ and $l \perp
Q$ and $Q \perp m$.

\ind Choose the point $a$ such that $P \perp_a l$, and the point $b$ such that
$l \perp_b Q$.

\ind By theorem~2.7(i) choose a point $c \from l$ such that $c \apart a,b$.

\ind By theorem~4.50(ii) choose the plane $R$ such that $R \perp_c l$.

\ind By theorem~4.49(vi) $R \apart P,Q$.

\ind Applying (1) to $R,Q$ (in place of $P,Q$) gives $R \perp m$.

\ind Applying (1) to $P,R$ (in place of $P,Q$) gives $P \perp m$.

This shows that $\forall P,Q\ \forall l,m\ (P \perp l \perp Q \perp m \imp P
\perp m)$.

\medbreak

(ii)

Consider any plane $P$ and any lines $l,m,n,o\liesin P$ such that $l \perp m$
and $m \perp n$ and $n \perp o$.

\ind By theorem~4.58 choose the planes $Q,R$ such that $P \perp_l Q$ and $P
\perp_n R$.

\ind Since $m \liesin P$ and $Q \perp_l P$ and $l \perp m$, theorem~4.57(iv)
gives $Q \perp m$.

\ind Since $m \liesin P$ and $R \perp_n P$ and $n \perp m$, theorem~4.57(iv)
gives $R \perp m$.

\ind Since $o \liesin P$ and $R \perp_n P$ and $n \perp o$, theorem~4.57(iv)
gives $R \perp o$.

\ind Hence by part~(i) $Q \perp o$,

\ind so choose the point $a$ such that $Q \perp_a o$.

\ind Then $a \in o \liesin P$ and $a \in Q$, so $a \in l$,

\ind so since $l \liesin Q$ theorem~4.49(iv) gives $l \perp_a o$, i.e., $l
\perp o$.

This shows that $\forall P\ \forall l,m,n,o\liesin P\ (l \perp m \perp n \perp o
\imp l \perp o)$.

\medbreak

(iii)

Consider any planes $P,Q$ and any lines $l,m$ such that $P \perp l$ and $l \perp
m$ and $m \perp Q$.

\ind Choose the point $a$ such that $l \perp_a m$.

\ind By theorem~4.50(ii) choose the plane $R$ such that $l \perp_a R$.

\ind Then by theorem~4.55(i) $m \liesin R$.

\ind Choose the point $b$ such that $m \perp_b Q$.

\ind Then $b \in m \liesin R$ and $b \in Q$.

\ind By theorem~4.53 choose the line $n$ such that $R \perp_b n$.

\ind Then by theorem~4.49(iv) $m \perp_b n$,

\ind so by theorem~4.55(i) $n \liesin Q$.

\ind Since $P \perp l \perp R \perp n$ part~(i) gives $P \perp n$.

\ind Hence $P \perp Q$.

This shows that $\forall P,Q\ \forall l,m\ (P \perp l \perp m \perp Q \imp P
\perp Q)$. \qed }

\theorem 5.7.

\item{(i)} $\forall P,Q\ \forall l,m\ \forall a,b,c,d\ (l \perp_a P \and P
\perp_b m \and m \perp_c Q \and Q \perp_d l \imp \seg ab \cong \seg cd \and \seg
ad \cong \seg bc)$

\item{(ii)} $\forall P\ \forall l,m,n,o\liesin P\ \forall a,b,c,d\ (l \perp_a n
\and n \perp_b m \and m \perp_c o \and o \perp_d l \imp \seg ab \cong \seg cd
\and \seg ad \cong \seg bc)$

\indentedlayout{

\proof

(i)

(First we prove a special case of this result, in which $P \apart Q$ and $l
\apart m$.)

Consider any separate planes $P,Q$, any separate lines $l,m$, and any points
$a,b,c,d$ such that $l \perp_a P$ and $P \perp_b m$ and $m \perp_c Q$ and $Q
\perp_d l$.

\ind By theorem~4.49(v) $a \apart b$ and $c \apart d$.

\ind By theorem~4.49(vi) $b \apart c$ and $a \apart d$.

\ind By theorem~4.49(ii) $P \meets_b m$ and $Q \meets_d l$,

\ind so $a \out m=bc$ and $c \out l=ad$,

\ind so $a,b,c$ and $a,c,d$ are contralinear.

\ind By theorem~4.59(ii) $l \parallel m$,

\ind so choose a plane $R$ such that $l,m \liesin R$.

\ind Then $a,b,c,d \in R$.

\ind By theorem~4.60(ii) $P \parallel Q$,

\ind so, since $c \in Q$, $c \out P$, so $P \apart R$, so $P \meets_{ab} R$;

\ind and, since $a \in P$, $a \out Q$, so $Q \apart R$, so $Q \meets_{cd} R$.

\ind Hence since $P \parallel Q$ theorem~2.36(vi) gives $ab \parallel cd$,

\ind so by theorem~2.37(ii) $c \sim_{ab,R} d$.

\ind Since $l \parallel m$ theorem~2.37(ii) gives $b \sim_{lR} c$.

\ind Hence by theorem~2.24(ii) $b \simapart_{ac,R} d$,

\ind so by theorem~5.4(i) $\angle bac \cong \angle dca$ and
$\angle bca \cong \angle dac$.

\ind Then by theorem~4.34(iv) (angle-side-angle) $\triangle bac \cong \triangle
dca$,

\ind so $\seg ab \cong \seg cd$ and $\seg ad \cong \seg bc$.

This shows that $\forall^\# P,Q\ \forall^\# l,m\ \forall a,b,c,d\ (l \perp_a P
\and P \perp_b m \and m \perp_c Q \and Q \perp_d l \imp \seg ab \cong \seg cd
\and \seg ad \cong \seg bc)$.~(1)

(Now consider the general case.)

Consider any planes $P,Q$, any lines $l,m$, and any points $a,b,c,d$ such that
$l \perp_a P$ and $P \perp_b m$ and $m \perp_c Q$ and $Q \perp_d l$.

\ind Suppose $\seg ab \incong \seg cd$.

\iind Then $\seg ab \incong \seg ac \OR \seg ac \incong \seg cd$,

\iind so by theorem~4.2(ii) $b \apart c \OR a \apart d$,

\iind so, in each case, by theorem~4.49(vi) $P \apart Q$.

\iind Also, $\seg ab \longer \seg cd \OR \seg ab \shorter \seg cd$,

\iind so by theorem~4.4(i) (positive line segments) $a \apart b \OR c \apart d$,

\iind so, in each case, by theorem~4.49(v) $l \apart m$.

\iind Applying (1) gives $\seg ab \cong \seg cd$,

\iind contrary to hypothesis.

\ind This shows that $\seg ab \cong \seg cd$.

\ind Suppose $\seg ad \incong \seg bc$.

\iind Then $\seg ad \incong \seg ac \OR \seg ac \incong \seg bc$,

\iind so by theorem~4.2(ii) $d \apart c \OR a \apart b$,

\iind so, in each case, by theorem~4.49(v) $l \apart m$.

\iind Also, $\seg ad \longer \seg bc \OR \seg ad \shorter \seg bc$,

\iind so by theorem~4.4 (positive line segments) $a \apart d \OR b \apart c$,

\iind so, in each case, by theorem~4.49(vi) $P \apart Q$.

\iind Applying (1) gives $\seg ad \cong \seg bc$,

\iind contrary to hypothesis.

\ind This shows that $\seg ad \cong \seg bc$.

This shows that $\forall P,Q\ \forall l,m\ \forall a,b,c,d\ (l \perp_a P \and P
\perp_b m \and m \perp_c Q \and Q \perp_d l \imp \seg ab \cong \seg cd \and \seg
ad \cong \seg bc)$.

\medbreak

(ii)

Consider any plane $P$, any lines $l,m,n,o\liesin P$, and any points $a,b,c,d$,
such that $l \perp_a n$ and ${n \perp_b m}$ and $m \perp_c o$ and $o \perp_d l$.

\ind By theorem~4.58 choose the plane $Q$ such that $Q \perp_n P$.

\ind Since $l \liesin P$ and $n \perp_a l$, theorem~4.57(iv) gives $Q \perp_a
l$.

\ind Since $m \liesin P$ and $n \perp_b m$, theorem~4.57(iv) gives $Q \perp_b
m$.

\ind By theorem~4.58 choose the plane $R$ such that $R \perp_o P$.

\ind Since $m \liesin P$ and $o \perp_c m$, theorem~4.57(iv) gives $R \perp_c
m$.

\ind Since $l \liesin P$ and $o \perp_d l$, theorem~4.57(iv) gives $R \perp_d
l$.

\ind Applying part~(i) to $Q,R$ and $l,m$ gives $\seg ab \cong \seg cd
\and \seg ad \cong \seg bc$.

This shows that $\forall P\ \forall l,m,n,o\liesin P\ \forall a,b,c,d\ (l
\perp_a n \and n \perp_b m \and m \perp_c o \and o \perp_d l \imp {\seg ab \cong
\seg cd} \and {\seg ad \cong \seg bc})$. \qed }

\theorem 5.8.

\item{(i)}
$$\eqalign{
P \preparallel Q &\iff \exists l\ P,Q \perp l \cr
&\iff \forall l\ (P \perp l \imp Q \perp l) \cr
&\iff \NOT\, \exists l\ (P \perp l \and \exists a,b\from l\ \pi_Q(a) \apart
\pi_Q(b)) \cr
&\iff \NOT\, \exists l\ (P \perp l \and \exists a,b\from Q\ \pi_l(a) \apart
\pi_l(b))
}\hskip150pt$$

\item{(ii)} $\forall P,Q,R\ (P \preparallel Q \and Q \perp R \imp P \perp R)$

\medskip\f
(Part~(i) shows that $P \preparallel Q$ is a negative statement, and hence can
be proved using the excluded middle, as in theorem~0.1.)

\indentedlayout{

\proof

(i)

Consider any planes $P,Q$.

\ind It is immediate from theorem~4.75(vi) that $\forall l\ (P \perp l \imp Q
\perp l) \iff \NOT\, \exists l\ (P \perp l \and \exists a,b\from l\ \pi_Q(a)
\apart \pi_Q(b)) \iff \NOT\, \exists l\ (P \perp l \and \exists a,b\from Q\
\pi_l(a) \apart \pi_l(b))$.

\ind Suppose $\forall l\ (P \perp l \imp Q \perp l)$.

\iind Choose a point $a \in P$.

\iind By theorem~4.53 choose the line $l$ such that $P \perp_a l$.

\iind By hypothesis this implies $Q \perp l$.

\iind Thus $\exists l\ P,Q \perp l$.

\ind This shows that $\forall l\ (P \perp l \imp Q \perp l) \imp \exists l\ P,Q
\perp l$.

\ind Suppose $\exists l\ P,Q \perp l$.

\iind Choose such a line $l$.

\iind Choose the points $a,b$ such that $P \perp_a l$ and $Q \perp_b l$.

\iind By theorem~2.7(i) choose a point $c\from l$ such that $a,b \apart c$.

\iind By theorem~4.50(ii) choose the plane $R$ such that $R \perp_c l$.

\iind By theorem~4.49(vi) $P,Q \apart R$,

\iind so by theorem~4.60(ii) $P,Q \parallel R$.

\iind Thus $P \preparallel Q$.

\ind This shows that $\exists l\ P,Q \perp l \imp P \preparallel Q$.

\ind Suppose $P \preparallel Q$.

\iind Choose a plane $R$ such that $P,Q \parallel R$.

\iind Consider any line $l$ such that $P \perp l$.

\iiind By theorem~5.5(iii) $R \perp l$, so $Q \perp l$.

\iind This shows that $\forall l\ (P \perp l \imp Q \perp l)$.

\ind This shows that $P \preparallel Q \imp \forall l\ (P \perp l \imp
Q \perp l)$.

This shows that the five statements are equivalent.

\medbreak

(ii)

Consider any planes $P,Q,R$ such that $P \preparallel Q$ and $Q \perp R$.

\ind Since $Q \perp R$ choose a line $l \liesin R$ such that $Q \perp l$.

\ind By theorem~3.5(ii) $Q \preparallel P$, which implies $P \perp l$,

\ind so $P \perp R$.

This shows that $\forall P,Q,R\ (P \preparallel Q \and Q \perp R \imp P \perp
R)$. \qed }

\theorem 5.9.

\item{(i)}
$$\eqalign{
l \preparallel m &\iff \exists P\ P \perp l,m \cr
&\iff \forall P\ (P \perp l \imp P \perp m) \cr
&\iff \NOT\, \exists P\ (P \perp l \and \exists a,b\from m\ \pi_P(a) \apart
\pi_P(b)) \cr
&\iff \NOT\, \exists P\ (P \perp l \and \exists a,b\from P\ \pi_m(a) \apart
\pi_m(b))
}\hskip140pt$$

\item{(ii)} $\forall P\ \forall l,m \liesin P\ (l \preparallel m \iff \exists
n \liesin P\ n \perp l,m \iff \forall n \liesin P\ (n \perp l \imp n \perp m))$

\medskip\f
(Part~(i) shows that $l \preparallel m$ is a negative statement.)

\indentedlayout{

\proof

(i)

Consider any lines $l,m$.

\ind It is immediate from theorem~4.75(vi) that $\forall P\ (P \perp l \imp P
\perp m) \iff \NOT\, \exists P\ (P \perp l \and \exists a,b\from m\ \pi_P(a)
\apart \pi_P(b)) \iff \NOT\, \exists P\ (P \perp l \and \exists a,b\from P\
\pi_m(a) \apart \pi_m(b))$.

\ind Suppose $\forall P\ (P \perp l \imp P \perp m)$.

\iind Choose a point $a \in l$.

\iind By theorem~4.50(ii) choose the plane $P$ such that $P \perp_a l$.

\iind By hypothesis this implies $P \perp m$.

\iind Thus $\exists P\ P \perp l,m$.

\ind This shows that $\forall P\ (P \perp l \imp P \perp m) \imp
\exists P\ P \perp l,m$.

\ind Suppose $\exists P\ P \perp l,m$.

\iind Choose the points $a,b$ such that $P \perp_a l$ and $P \perp_b m$.

\iind By theorem~2.7(iv) choose a point $c\from P$ such that $a,b \apart c$.

\iind By theorem~4.53 choose the line $n$ such that $P \perp_c n$.

\iind By theorem~4.49(v) $l,m \apart n$,

\iind so by theorem~4.59(ii) $l,m \parallel n$.

\iind Thus $l \preparallel m$.

\ind This shows that $\exists P\ P \perp l,m \imp l \preparallel m$.

\ind Suppose $l \preparallel m$.

\iind Choose a line $n$ such that $l,m \parallel n$.

\iind Consider any plane $P$ such that $P \perp l$.

\iiind By theorem~5.5(i) $P \perp n$, so $P \perp m$.

\iind This shows that $\forall P\ (P \perp l \imp P \perp m)$.

\ind This shows that $l \preparallel m \imp \forall P\ (P \perp l \imp P \perp
m)$.

This shows that the five statements are equivalent.

\medbreak

(ii)

Consider any plane $P$ and any lines $l,m \liesin P$.

\ind Suppose $l \preparallel m$.

\iind Choose a plane $Q$ such that $Q \perp l,m$.

\iind By theorem~4.49(i) $l \liesout Q$,

\iind so since $l \liesin P$ this gives $P \apart Q$.

\iind Choose the points $a,b$ such that $Q \perp_a l$ and $Q \perp_b m$.

\iind Then $a \in l \liesin P$ and $b \in m \liesin P$ and $a,b \in Q$,

\iind so $P \meets Q$, so choose the line $n$ such that $P \meets_n Q$,

\iind giving $a,b \in n$.

\iind Since $Q \perp_a l$ and $a \in n \liesin Q$, theorem~4.49(iv) gives $n
\perp_a l$.

\iind Since $Q \perp_b m$ and $b \in n \liesin Q$, theorem~4.49(iv) gives $n
\perp_b m$.

\iind Thus $\exists n \liesin P\ n \perp l,m$.

\ind This shows that $l \preparallel m \imp \exists n \liesin P\ n \perp l,m$.

\ind Suppose $\exists n \liesin P\ n \perp l,m$.

\iind Choose such a line $n_0$.

\iind Consider any line $n \liesin P$ such that $n \perp l$.

\iiind Since $l,m,n_0,n \liesin P$ and $n \perp l \perp n_0 \perp m$,
theorem~5.6(ii) gives $n \perp m$.

\iind This shows that $\forall n \liesin P\ (n \perp l \imp n \perp m)$.

\ind This shows that $\exists n \liesin P\ n \perp l,m \imp
\forall n \liesin P\ (n \perp l \imp n \perp m)$.

\ind Suppose $\forall n \liesin P\ (n \perp l \imp n \perp m)$.

\iind Choose a point $a \from l$.

\iind By theorem~4.44 choose the line $n \liesin P$ such that $n \perp_a l$.

\iind By hypothesis this implies $n \perp m$.

\iind Choose the point $b$ such that $n \perp_b m$.

\iind By theorem~4.58 choose the plane $Q$ such that $P \perp_n Q$.

\iind Since $l \liesin P$ and $Q \perp_n P$ and $n \perp_a l$, theorem~4.57(iv)
gives $Q \perp_a l$.

\iind Since $m \liesin P$ and $Q \perp_n P$ and $n \perp_b m$, theorem~4.57(iv)
gives $Q \perp_b m$.

\iind Thus $\exists Q\ Q \perp l,m$,

\iind so $l \preparallel m$.

\ind This shows that $\forall n \liesin P\ (n \perp l \imp n \perp m) \imp
l \preparallel m$.

This shows that $\forall P\ \forall l,m \liesin P\ (l \preparallel m \iff
\exists n \liesin P\ n \perp l,m \iff \forall n \liesin P\ (n \perp l \imp n
\perp m))$. \qed }

\theorem 5.10. $\forall P\ \forall l,m,l',m'\liesin P\ (l' \perp l \and l
\meets m \and m \perp m' \imp l' \meets m')$

\indentedlayout{

\proof

Consider any plane $P$ and any lines $l,m,l',n' \liesin P$ such that $l' \perp
l$ and $l \meets m$ and $m \perp m'$.

\ind Choose the point $a$ such that $l \meets_a m$.

\ind By theorem~4.44(i) choose the line $l'' \liesin P$ such that $l \perp_a
l''$,

\ind and the line $m'' \liesin P$ such that $m \perp_a m''$.

\ind Then by theorem~5.9(ii) $l' \preparallel l''$ and $m' \preparallel m''$,

\ind and since $l'' \perp_a l \apart m \perp_a m''$ theorem~4.44(ii) gives $l''
\apart m''$,

\ind so $l'' \meets_a m''$.

\ind Since $l' \preparallel l'' \meets m'' \preparallel m'$ theorem~3.4(ix)
gives $l' \meets m''$, so $l' \meets m'$.

This shows that $\forall P\ \forall l,m,l',m'\liesin P\ (l' \perp l \and l
\meets m \and m \perp m' \imp l' \meets m')$. \qed }

\theorem 5.11.

\item{(i)} $\forall P,Q,R\ \forall l,m\ (P \perp_l R \and Q \perp_m R \imp (
P \preparallel Q \iff l \preparallel m))$

\item{(ii)} $\forall P,Q\ \forall l,m\liesin P\ (P \perp_m Q \imp (l \apart m
\iff l \liesout Q))$

\item{(iii)} $\forall P,Q\ \forall l,m\liesin P\ (P \perp_m Q \imp (l \meets m
\iff Q \meets l))$

\indentedlayout{

\proof

(i)

Consider any planes $P,Q,R$ and any lines $l,m$ such that $P \perp_l R$ and $Q
\perp_m R$.

\ind Then $l,m \liesin R$.

\ind Suppose $l \preparallel m$.

\iind By theorem~5.9(ii) choose a line $n \liesin R$ such that $l,m \perp n$.

\iind Choose the points $a,b$ such that $l \perp_a n$ and $m \perp_b n$.

\iind By theorem~4.57(iv) $P \perp_a n$ and $Q \perp_b n$,

\iind so $P \preparallel Q$.

\ind This shows that $l \preparallel m \imp P \preparallel Q$.

\ind Conversely suppose $P \preparallel Q$.

\iind Now $P \meets_l R$ and $Q \meets_m R$,

\iind so by theorem~3.7 $l \preparallel m$.

\ind This shows that $P \preparallel Q \imp l \preparallel m$.

This shows that $\forall P,Q,R\ \forall l,m\ (P \perp_l R \and Q \perp_m R \imp
( P \preparallel Q \iff l \preparallel m))$.

\medbreak

(ii)

Consider any planes $P,Q$ and any lines $l,m \liesin P$ such that $P \perp_m Q$.

\ind Then $P \meets_m Q$,

\ind so since $l \liesin P$ this gives $\forall a\from l\ (a \out m \iff a \out
Q)$,

\ind so $l \apart m \iff \exists a\from l\ a \out m \iff \exists a\from l\ a
\out Q \iff l \liesout Q$.

This shows that $\forall P,Q\ \forall l,m \liesin P\ (P \perp_m Q \imp (l \apart
m \iff l \liesout Q))$.

\medbreak

(iii)

Consider any planes $P,Q$ and any lines $l,m \liesin P$ such that $P \perp_m Q$.

\ind Then $P \meets_m Q$,

\ind so since $l \liesin P$ this gives $\forall c\from l\ (c \in m \iff c \in
Q)$,

\ind so $\exists c\ c \in l,m \iff \exists c\ c \in l,Q$.

\ind By part~(ii) $l \apart m \iff l \liesout Q$.

\ind Thus $l \meets m \iff Q \meets l$.

This shows that $\forall P,Q\ \forall l,m\liesin P\ (P \perp_m Q \imp (l \meets
m \iff Q \meets l))$. \qed }

\theorem 5.12.

\item{(i)} $\forall l,m\ \forall a,b,a',b' \from l\ (\seg{\pi_m(a)}{\pi_m(b)}
\incong \seg{\pi_m(a')}{\pi_m(b')} \imp \seg ab \incong \seg{a'}{b'})$

\item{(ii)} $\forall l,m\ \forall c,d\from l\ (\pi_m(c)
\apart \pi_m(d) \imp \forall b\from m\ \exists a\from l\ \pi_m(a)=b)$

\item{(iii)} $\forall l,m\ \forall a,b,c,d\from l\
(\T(\pi_m(a),\pi_m(b),\pi_m(c),\pi_m(d)) \imp \T(a,b,c,d))$

\indentedlayout{

\proof

(i)

Consider any lines $l,m$, and any points $a,b,a',b'\from l$ such that
$\seg{\pi_m(a)}{\pi_m(b)} \incong \seg{\pi_m(a')}{\pi_m(b')}$.

\ind By theorem~4.64(i) choose the planes $P,Q,P',Q'$ such that $a \in P$ and
$b \in Q$ and $a' \in P'$ and $b' \in Q'$ and $P,Q,P',Q' \perp m$.

\ind Define the projections $a_1 \equiv \pi_m(a)$, $b_1 \equiv \pi_m(b)$, $a'_1
\equiv \pi_m(a')$, $b'_1 \equiv \pi_m(b')$ of $a,b,a',b'$ onto $m$.

\ind Thus $P \perp_{a_1} m$ and $Q \perp_{b_1} m$ and $P' \perp_{a'_1} m$ and
$Q' \perp_{b'_1} m$ and by theorem~5.8(i) $P \preparallel Q,P',Q'$.

\ind Since $\I{a_1}{b_1}$ we have $\l{a_1}{b_1} \OR \s{a_1}{b_1}$,

\ind so by theorem~4.4(i) $a_1 \apart b_1 \OR a'_1 \apart b'_1$,

\ind so, since $P,Q,P',Q' \meets m$, theorem~3.9(i) gives $a \apart b \OR a'
\apart b'$ and $P,Q,P',Q' \meets l$.

\ind If $a \apart b$ then by theorem~4.4(v) $a' \apart b' \OR \seg{a'}{b'}
\shorter \seg ab$.

\ind If $a' \apart b'$ then by theorem~4.4(v) $a \apart b \OR \seg ab
\shorter \seg{a'}{b'}$.

\ind Thus we can say $(a \apart b \and a' \apart b') \OR \I ab$.

\ind Suppose $a \apart b$ and $a' \apart b'$.

\iind By theorem~3.9(i) $a_1 \apart b_1$ and $a'_1 \apart b'_1$,

\iind so by theorem~4.49(vi) $P \apart Q$ and $P' \apart Q'$,

\iind so by theorem~3.5(iv) $P \parallel Q$ and $P' \parallel Q'$.

\iind By theorem~2.27(vi) $\T(a,b,a',b') \OR \T(b,a,a',b')$.

\iind Suppose $\T(a,b,a',b')$.

\iiind Choose points $d,e$ such that $\B_4(d,a,b,e)$ and $\B_4(d,a',b',e)$.

\iiind Then $d \in l$ and $a \sim_d b \sim_d a' \sim_d b'$.

\iiind By theorem~3.8(i) choose the line $m^*$ such that $d \in m^*$ and $m
\preparallel m^*$.

\iiind By theorem~5.9(i) $P,Q,P',Q' \perp m^*$,

\iiind so choose the points $a_0,b_0,a'_0,b'_0$ such that $P \perp_{a_0} m^*$
and $Q \perp_{b_0} m^*$ and $P' \perp_{a'_0} m^*$ and $Q' \perp_{b'_0} m^*$.

\iiind By theorem~3.9(iv,v) $\B(d,a_0,b_0)$ and $\B(d,a'_0,b'_0)$ and
$a_0 \sim_d b_0 \sim_d a'_0 \sim_d b'_0$.

\iiind By theorem~5.7(i) $\seg{a_0}{b_0} \cong \seg{a_1}{b_1} \incong
\seg{a'_1}{b'_1} \cong \seg{a'_0}{b'_0}$,

\iiind so $\I ab \OR a \apart a_0 \OR b \apart b_0 \OR a' \apart a'_0 \OR b'
\apart b'_0$.

\iiind Since $P \meets_{a_0} m^*$ the case $a \apart a_0$ gives $a \out m^*$,
so $l \apart m^*$, so $l \meets_d m^*$.

\iiind Similarly the cases $b \apart b_0$ and $a' \apart a'_0$ and $b' \apart
b'_0$ also imply $l \meets_d m^*$.

\iiind Hence we have $\I ab \OR l \meets_d m^*$.

\iiind Suppose $l \meets_d m^*$.

\iiiind Choose the plane $R$ such that $l,m^* \liesin R$.

\iiiind Then $d,a,b,a',b',a_0,b_0,a'_0,b'_0 \in R$,

\iiiind and $a_0,b_0,a'_0,b'_0 \out l$,

\iiiind so by theorem~2.23(vi) $a_0 \sim_{lR} b_0 \sim_{lR} a'_0 \sim_{lR}
b'_0$.

\iiiind Since $P \parallel Q$ we have $a \out Q$,

\iiiind so by theorem~4.52 choose the point $c \apart a$ such that $Q \perp_c
ac$.

\iiiind By theorem~5.9(i) $m^* \preparallel ac$,

\iiiind so by theorem~3.4(xi) $ac \liesin R$,

\iiiind and by theorem~3.4(ix) $l \meets m^* \preparallel ac$, i.e., $l \meets_a
ac$,

\iiiind so $b \out ac$, i.e., the points $a,b,c$ are contralinear and $l
\apart ac$,

\iiiind so, by theorem~3.10(iv), from $\B(d,a,b)$ we infer $\B(b_0,c,b)$.

\iiiind Moreover since $Q \perp_c ac$ the angle $\angle acb$ is right.

\iiiind Similarly (replacing $a,b$ by $a',b'$) we construct a point $c'\from R$
such that $m^* \preparallel a'c'$ and $a',b',c'$ are contralinear and
$\B(b'_0,c',b')$ and $\angle{a'}{c'}{b'}$ is right, so $\angle acb \cong
\angle{a'}{c'}{b'}$.

\iiiind Then by theorem~2.17(vii) $c \sim_{lR} b_0 \sim_{lR} b'_0 \sim_{lR}
c'$.

\iiiind Then since $ac \preparallel m^* \preparallel a'c'$ theorem~5.4(ii)
gives $\angle bac \cong \angle{b'}{a'}{c'}$.

\iiiind Since $P \perp_{a_1} m \perp_{b_1} Q \perp_c ac$ theorem~5.6(i) gives
$P \perp ac$,

\iiiind and since $a \in P,ac$ this means $P \perp_a ac$.

\iiiind Hence by theorem~5.7(i) $\seg{a_1}{b_1} \cong \seg ac$.

\iiiind Similarly $\seg{a'_1}{b'_1} \cong \seg{a'}{c'}$.

\iiiind Hence $\seg ac \cong \seg{a_1}{b_1} \incong \seg{a'_1}{b'_1} \cong
\seg{a'}{c'}$.

\iiiind Applying theorem 4.34(iii) (angle-side-angle) to the triangles
$\triangle acb,\triangle{a'}{c'}{b'}$ gives $\I ab$.

\iiind This shows that $l \meets_d m^* \imp \I ab$.

\iiind Hence in both cases $\I ab$.

\iind This shows that $\T(a,b,a',b') \imp \I ab$.

\iind Similarly we show $\T(b,a,a',b') \imp \seg ba \incong \seg{a'}{b'}$.

\iind Hence in both cases $\I ab$.

\ind This shows that $a \apart b \and a' \apart b' \imp \I ab$.

\ind Hence in both cases $\I ab$.

This shows that $\forall l,m\ \forall a,b,a',b'\from l\
(\seg{\pi_m(a)}{\pi_m(b)} \incong \seg{\pi_m(a')}{\pi_m(b')} \imp \I ab)$.

\medbreak

(ii)

Consider any lines $l,m$, any points $c,d\from l$ such that $\pi_m(c) \apart
\pi_m(d)$, and any point $b\from m$.

\ind Then $\pi_m(c) \apart b \OR b \apart \pi_m(d)$.

\ind Suppose $\pi_m(c) \apart b$.

\iind By theorem~4.50(ii) choose the plane $P$ such that $P \perp_b m$

\iind Choose the plane $Q$ such that $c \in Q$ and $Q \perp_{\pi_m(c)} m$.

\iind By theorem~4.49(vi) $P \apart Q$,

\iind so by theorem~4.60(ii) $P \parallel Q$.

\iind By theorem~4.70(iii) $d \out Q$,

\iind so $l \liesout Q$,

\iind so since $c \in Q,l$ this gives $Q \meets_c l$.

\iind Theorem~3.1(v) says $Q \meets l \imp P \meets l \OR P \meets Q$,

\iind but since $P \parallel Q$ this gives $P \meets l$.

\iind Choose the point $a$ such that $P \meets_a l$.

\iind Then $\pi_m(a) = b$.

\iind Thus $\exists a\from l\ \pi_m(a) = b$.

\ind This shows that $\pi_m(c) \apart b \imp \exists a\from l\ \pi_m(a) = b$.

\ind Similarly $b \apart \pi_m(d) \imp \exists a\from l\ \pi_m(a) = b$.

\ind Thus in both cases $\exists a\from l\ \pi_m(a) = b$.

This shows that $\forall l,m\ \forall c,d\from l\ (\pi_m(c) \apart \pi_m(d) \imp
\forall b\from m\ \exists a\from l\ \pi_m(a)=b)$.

\medbreak

(iii)

Consider any lines $l,m$ and any points $a,b,c,d\from l$ such that
$\T(\pi_m(a),\pi_m(b),\pi_m(c),\pi_m(d))$.

\ind Choose points $e',f'$ such that $\B_4(e',\pi_m(a),\pi_m(b),f')$ and
$\B_4(e',\pi_m(c),\pi_m(d),f')$.

\ind Then $\pi_m(a) \apart \pi_m(b)$,

\ind and $e',f' \in \pi_m(a)\pi_m(b) = m$,

\ind so by part~(ii) choose points $e,f\from l$ such that $\pi_m(e)=e'$ and
$\pi_m(f)=f'$.

\ind By theorem~4.71(iii) $\B_4(e,a,b,f)$ and $\B_4(e,c,d,f)$,

\ind so $\T(a,b,c,d)$.

This shows that $\forall l,m\ \forall a,b,c,d\from l\
(\T(\pi_m(a),\pi_m(b),\pi_m(c),\pi_m(d)) \imp \T(a,b,c,d))$. \qed }

\theorem 5.13.
$\forall P\ \forall a,b,c,d\from P\ (a \apart b \and c \apart d \and ab
\parallel cd \and \seg ab \cong \seg cd \and a \simapart_{bc,P} d \imp {ac
\parallel bd} \and {\seg ac \cong \seg bd})$

\indentedlayout{

\proof

Consider any plane $P$ and any points $a,b,c,d\from P$ such that $a \apart b$
and $c \apart d$ and $ab \parallel cd$ and $\seg ab \cong \seg cd$ and $a
\simapart_{bc,P} b$.

\ind Since $ab \parallel cd$, we have $ab \apart cd$ and $a,b \out cd$, so
$a,b \apart c,d$.

\ind Since $a \simapart_{bc,P} d$ and $ab \parallel cd$, theorem~5.4(i) gives
$\angle cba \cong \angle bcd$,

\ind so by theorem~4.25(ii) (side-angle-side) $\triangle cba \cong \triangle
bcd$, i.e., $\seg ac \cong \seg bd$,

\ind so by theorem~4.24(ii) (side-side-side) $\angle bca \cong \angle cbd$,

\ind so, since $a \simapart_{bc,P} d$, theorem~5.4(i) gives $ac \parallel bd$.

This shows that $\forall P\ \forall a,b,c,d\from P\ (a \apart b \and c \apart d
\and ab \parallel cd \and \seg ab \cong \seg cd \and a \simapart_{bc,P} d \imp
{ac \parallel bd} \and {\seg ac \cong \seg bd})$. \qed }

\theorem 5.14.

\item{(i)} $\forall^\text{cl} a,b,c\ \exists d,e\apart b\ (\B(a,b,e) \and a
\simapart_{bc,abc} d \and c \simapart_{bd,abc} e \and \angle bac \cong \angle
dbe \and \angle bca \cong \angle cbd)$

(\ic{Angles $\angle abc$ and $\angle bac$ and $\angle bca$ sum to $180^\circ$.})

\item{(ii)} $\forall^\#a,b,c\ \forall^\#a',b',c'\ (\angle bac \cong
\angle{b'}{a'}{c'} \and \angle acb \cong \angle{a'}{c'}{b'} \imp \angle abc
\cong \angle{a'}{b'}{c'})$

\indentedlayout{

\proof

(i)

Consider any contralinear points $a,b,c$.

\ind Since $b \out ac$, by axiom~3.1 (theorem~5.2(ii)) choose a line $l$ such
that $b \in l$ and $ac \parallel l$.

\ind Since $ac \parallel l$, choose a plane $P$ such that $ac,l \liesin P$.

\ind Then $a,b,c \in P$, so in fact $P=abc$.

\ind Choose a point $d_1 \from l$ such that $d_1 \apart b$.

\ind Choose a point $d_2$ such that $\B(d_1,b,d_2)$.

\ind Then $d_1 \in l \liesin P$ and $d_2 \liesin d_1b = l \liesin P$.

\ind Since $ac \parallel l$, theorem~2.32 gives $a,c \out l = bd_1 = bd_2$,

\ind so $d_1,d_2 \out ab$,

\ind so $d_1 \simapart_{ab,P} d_2$,

\ind so $c \sim_{ab,P} d_1;d_2$.

\ind Choose a point $d$ as $d_1$ or $d_2$ such that $c \sim_{ab,P} d$, and
choose $d^*$ as the other one, giving $c \simapart_{ab,P} d^*$.

\ind Then $d,d^* \in l \liesin P$ and $\B(d,b,d^*)$.

\ind Choose a point $e$ such that $\B(a,b,e)$.

\ind Then $e \in ab \liesin P$,

\ind and, since $a \out l$ and $b \in l$, theorem~2.17(viii) gives $a
\simapart_{lP} e$.

\ind Also,
$$\eqqalign\quad{
\angle bac &\cong \angle ab{d^*} &\text{by theorem~5.4(i) (taking $n$ as
$ab$)}\cr
&\cong \angle ebd &\text{by theorem~4.32(i) (opposite angles)}\cr
&\cong \angle dbe &\text{by theorem~4.19(i).}\cr
}$$

\ind Since $ac \parallel l$ theorem~2.37(ii) gives $a \sim_{lP} c$,

\ind so since $l=bd$ and $c \sim_{ab,P} d$ theorem~2.24(ii) gives
$a \simapart_{bc,P} d$.

\ind By theorem~5.4(i) (taking $n$ as $bc$) $\angle bca \cong \angle cbd$.

\ind Finally, $c \sim_{lP} a \simapart_{lP} e$.

\ind Thus $\exists d,e\apart b\ (\B(a,b,e) \and a \simapart_{bc,P} d \and c
\simapart_{bd,P} e \and \angle bac \cong \angle dbe \and \angle bca \cong
\angle cbd)$.

This shows that $\forall^\text{cl} a,b,c\ \exists d,e\apart b\ (\B(a,b,e) \and a
\simapart_{bc,abc} d \and c \simapart_{bd,abc} e \and \angle bac \cong \angle
dbe \and \angle bca \cong \angle cbd)$.

\medbreak

(ii)

Consider any separate points $a,b,c$ and separate points $a',b',c'$ such that
$\angle bac \cong \angle{b'}{a'}{c'}$ and $\angle acb \cong \angle{a'}{c'}{b'}$.

\ind Suppose $c \out ab$.

\iind Then $a,b,c$ are contralinear,

\iind so by theorem~4.22 $a',b',c'$ are contralinear.

\iind By part~(i) choose points $d,e \apart b$ such that $\B(a,b,e)$ and $a
\simapart_{bc,abc} d$ and $c \simapart_{bd,abc} e$ and $\angle bac \cong \angle
dbe$ and $\angle bca \cong \angle cbd$,

\iind and choose points $d',e' \apart b'$ such that $\B(a',b',e')$ and $a'
\simapart_{b'c',a'b'c'} d'$ and $c' \simapart_{b'd',a'b'c'} e'$ and
$\angle{b'}{a'}{c'} \cong \angle{d'}{b'}{e'}$ and $\angle{b'}{c'}{a'} \cong
\angle{c'}{b'}{d'}$.

\iind Then $\angle dbe \cong \angle bac \cong \angle{b'}{a'}{c'} \cong
\angle{d'}{b'}{e'}$,

\iind and $\angle cbd \cong \angle bca \cong \angle{b'}{c'}{a'} \cong
\angle{c'}{b'}{d'}$.

\iind By theorem~4.28(iv) (addition of angles) $\angle cbe \cong
\angle{c'}{b'}{e'}$,

\iind so by theorem~4.31(ii) (supplementary angles) $\angle abc \cong
\angle{a'}{b'}{c'}$.

\ind This shows that $c \out ab \imp \angle abc \cong \angle{a'}{b'}{c'}$.

\ind Suppose $c \in ab$.

\iind Since $\angle bac \cong \angle{b'}{a'}{c'}$ theorem~4.22 gives $c' \in
a'b'$.

\iind Also, by axiom~2.6, $\B(c,a,b) \OR \B(b,c,a) \OR \B(a,b,c)$.

\iind Suppose $\B(c,a,b)$.

\iiind Since $\angle bac \cong \angle{b'}{a'}{c'}$ theorem~4.21(vii) (full
angles) gives $\B(c',a',b')$,

\iiind so by theorem~4.20(ii) (null angles) $\angle abc = \angle aba \cong
\angle{a'}{b'}{a'} = \angle{a'}{b'}{c'}$.

\iind This shows that $\B(c,a,b) \imp \angle abc \cong \angle{a'}{b'}{c'}$.

\iind Suppose $\B(b,c,a)$.

\iiind Since $\angle acb \cong \angle{a'}{c'}{b'}$ theorem~4.21(vii) gives
$\B(b',c',a')$,

\iiind so by theorem~4.20(ii) $\angle abc = \angle aba \cong \angle{a'}{b'}{a'}
= \angle{a'}{b'}{c'}$.

\iind This shows that $\B(b,c,a) \imp \angle abc \cong \angle{a'}{b'}{c'}$.

\iind Suppose $\B(a,b,c)$.

\iiind Then $b \sim_a c$ and $a \sim_c b$,

\iiind so by theorem~4.20(viii) (null angles) $b' \sim_{a'} c'$ and $a'
\sim_{c'} b'$,

\iiind so $\NOT\B(b',a',c')$ and $\NOT\B(a',c',b')$.

\iiind Axiom~2.6 gives $\B(b',a',c') \OR \B(a',c',b') \OR \B(a',b',c')$,

\iiind so in fact $\B(a',b',c')$.

\iiind Thus by theorem~4.21(i) $\angle abc \cong \angle{a'}{b'}{c'}$.

\iind This shows that $\B(a,b,c) \imp \angle abc \cong \angle{a'}{b'}{c'}$.

\iind Hence in all three cases $\angle abc \cong \angle{a'}{b'}{c'}$.

\ind This shows that $c \in ab \imp \angle abc \cong \angle{a'}{b'}{c'}$.

\ind Hence by theorem~0.1 $\angle abc \cong \angle{a'}{b'}{c'}$.

This shows that $\forall^\#a,b,c\ \forall^\#a',b',c'\ (\angle bac \cong
\angle{b'}{a'}{c'} \and \angle acb \cong \angle{a'}{c'}{b'} \imp \angle abc
\cong \angle{a'}{b'}{c'})$. \qed }

\theorem 5.15. ($45^\circ$)

\f
$\forall^\# a,b,c\ \forall^\# a',b',c'\ (\angle abc, \angle{a'}{b'}{c'}
\areright \and \angle cab \cong \angle acb \and \angle{c'}{a'}{b'} \cong
\angle{a'}{c'}{b'} \imp \newline {\angle bac \cong \angle{b'}{a'}{c'}})$

\indentedlayout{

\proof

Consider any separate points $a,b,c$ and separate points $a',b',c'$ such that
$\angle abc,\angle{a'}{b'}{c'}$ are right and $\angle cab \cong \angle acb$ and
$\angle{c'}{a'}{b'} \cong \angle{a'}{c'}{b'}$.

\ind Since $\angle abc$ and $\angle{a'}{b'}{c'}$ are right theorem~4.37(xv)
tells us that $a,b,c$ and $a',b',c'$ are contralinear,

\ind so choose the plane $P \equiv abc$.

\ind By theorem~4.3(iv) choose the point $b^*$ such that $b \sim_c b^*$ and
$\seg{b'}{c'} \cong \seg{b^*}c$.

\ind By theorem~4.44 choose the line $l \liesin P$ such that $bc \perp_{b^*} l$.

\ind Since $\angle abc$ is right we have $ab \perp_b bc$,

\ind so by theorem~5.9(ii) $l \preparallel ab$.

\ind On the other hand, since $a,b,c$ are contralinear we have $ac \meets_a ab$,

\ind so by theorem~3.4(ix) $ac \meets l$.

\ind Choose the point $a^*$ such that $ac \meets_{a^*} l$.

\ind Since $a,b,c$ are contralinear we have $a \out bc=b^*c$, so $b^* \out ac$,

\ind so $b^* \apart a^*$,

\ind and since $bc \perp_{b^*} l$ this means $\angle{a^*}{b^*}c$ is right,

\ind so by theorem~4.37(xv) $a^*,b^*,c$ are contralinear.

\ind Since $bc \perp l$ we have $bc \apart l$,

\ind so since $b \sim_c b^*$ theorem~3.10(v) gives $a \sim_c a^*$,

\ind so by theorem~5.4(iii) $\angle cab \cong \angle c{a^*}{b^*}$,

\ind so by theorem~4.19(i) $\angle bac \cong \angle{b^*}{a^*}c$.

\ind Also
$$\hskip-5pt\eqqalign{}{
\angle c{a^*}{b^*} &\cong \angle cab &\text{as just stated}\cr
&\cong \angle acb &\text{by hypothesis}\cr
&= \angle{a^*}c{b^*}
&\text{by theorem~2.62(iv), since $a \sim_c a^*$ and $b \sim_c b^*$,}\cr
}$$

\ind so by theorem~4.34(iv) (angle-side-angle) $\triangle c{a^*}{b^*} \cong
\triangle{a^*}c{b^*}$.

\ind Since $\angle{c'}{a'}{b'} \cong \angle{a'}{c'}{b'}$ theorem~4.34(iv) also
gives $\triangle{c'}{a'}{b'} \cong \triangle{a'}{c'}{b'}$.

\ind Thus $\seg{b^*}{a^*} \cong \seg{b^*}c \cong \seg{b'}{c'} \cong
\seg{b'}{a'}$;

\ind also $\angle{a^*}{b^*}c \cong \angle{a'}{b'}{c'}$, since both are right,

\ind so by theorem~4.25(ii) (side-angle-side) $\triangle{a^*}{b^*}c \cong
\triangle{a'}{b'}{c'}$,

\ind so by theorem~4.24(ii) (side-side-side) $\angle{b^*}{a^*}c
\cong \angle{b'}{a'}{c'}$.

\ind Thus $\angle bac \cong \angle{b^*}{a^*}c \cong \angle{b'}{a'}{c'}$.

This shows that $\forall^\# a,b,c\ \forall^\# a',b',c'\ (\angle abc,
\angle{a'}{b'}{c'} \areright \and \angle cab \cong \angle acb \and
\angle{c'}{a'}{b'} \cong \angle{a'}{c'}{b'} \imp \angle bac \cong
\angle{b'}{a'}{c'})$. \qed }

\defn The \i{separation} between two preparallel lines $l,m$, $\sep(l,m)$, is
the height of any point of $l$ above $m$.

\medskip\f
(Recall the concept of \i{height}, defined before theorem~4.74.)

\theorem 5.16.

\item{(i)} The separation between preparallel lines $l$ and $m$ is independent
of the choice of the point $a\from l$, up to congruence.

\item{(ii)} $\forall l,m\ (l \preparallel m \imp \forall a\from l\ \forall
b\from m\ (\pi_m(a) \apart b \iff a \apart \pi_l(b)))$

\item{(iii)} $\forall l,m\ (l \preparallel m \imp \sep(l,m) \cong \sep(m,l))$

\item{(iv)} $\forall l,m\ (l \preparallel m \imp (l \apart m \iff \sep(l,m)
\text{ is positive}))$

\indentedlayout{

\proof

(i)

Consider any preparallel lines $l,m$.

\ind Choose a plane $P$ such that $l,m \liesin P$.

\ind Consider any $a,b \from l$.

\iind Define the points $a^* \equiv \pi_m(a)$ and $b^* \equiv \pi_m(b)$.

\iind By theorem~4.64(i) choose the planes $P,Q$ such that $a \in P$ and $P
\perp_{a^*} m$ and $b \in Q$ and $Q \perp_{b^*} m$.

\iind By theorem~5.9(i) $P,Q \perp l$,

\iind so $P \perp_a l$ and $Q \perp_b l$.

\iind Hence by theorem~5.7(i) $\seg a{a^*} \cong \seg b{b^*}$,

\iind so $\height(a,m) \cong \height(b,m)$.

\ind This shows that $\sep(l,m)$ is independent of the choice of point of $l$.

This proves part~(i).

\medbreak

(ii)

Consider any preparallel lines $l,m$.

\ind Consider any points $a\from l$ and $b\from m$.

\iind By theorem~4.64(i) choose the planes $P,Q$ such that $a \in P$ and $P
\perp m$ and $b \in Q$ and $Q \perp l$.

\iind Then $P \perp_{\pi_m(a)} m$ and $Q \perp_{\pi_l(b)} l$.

\iind By theorem~5.9(i) $P \perp l$ and $Q \perp m$,

\iind so $P \perp_a l$ and $Q \perp_b m$.

\iind By theorem~4.49(vi) $\pi_m(a) \apart b \iff P \apart Q \iff a \apart
\pi_l(b)$.

\ind This shows that $\forall a\from l\ \forall b\from m\ (\pi_m(a) \apart b
\iff a \apart \pi_l(b))$.

This shows that $\forall l,m\ (l \preparallel m \imp \forall a\from l\ \forall
b\from m\ (\pi_m(a) \apart b \iff a \apart \pi_l(b)))$.

\medbreak

(iii)

Consider any preparallel lines $l,m$.

\ind Choose a point $a\in l$.

\ind Define the point $a^* \equiv \pi_m(a)$.

\ind By part~(ii) $\pi_l(a^*) = a$,

\ind so $\sep(l,m) \cong \seg a{a^*} \cong \sep(m,l)$.

This shows that $\forall l,m\ (l \preparallel m \imp \sep(l,m) \cong
\sep(m,l))$.

\medbreak

(iv)

Consider any preparallel lines $l,m$.

\ind Choose a point $a\in l$.

\ind By theorem~4.64(i) choose the plane $P$ such that $a \in P$ and $P \perp
m$.

\ind Thus $P \perp_{a^*} m$, where $a^* \equiv \pi_m(a)$.

\ind Then $P \meets_{a^*} m$.

\ind If $l \apart m$ then by theorem~3.4(iv) $l \parallel m$, so $a \apart
a^*$, so $\sep(l,m) \cong \seg a{a^*}$ is positive.

\ind Suppose $\sep(l,m)$ is positive.

\iind Then $a \apart a^*$,

\iind but $P \meets_{a^*} m$ and $a \in P$, so $a \out m$,

\iind so $l \apart m$.

\ind This shows that $\sep(l,m) \text{ is positive} \imp l \apart m$.

This shows that $\forall l,m\ (l \preparallel m \imp (l \apart m \iff \sep(l,m)
\text{ is positive}))$. \qed }

\subhead{5.3. Points lying on a circle}
As before, consider any Euclidean incidence-order-congruence geometry.

\theorem 5.17. $\forall^\text{cl} a,b,c\ \forall b^*\ (\seg ab \cong \seg ac
\and \B(b,a,b^*) \imp \angle{b^*}ac \cong 2 \cdot \angle abc)$

\indentedlayout{

\proof

Consider any contralinear points $a,b,c$ such that $\seg ab \cong \seg ac$, and
any point $b^*$ such that $\B(b,a,b^*)$.

\ind Since $c \out ab$, by axiom~3.1 choose a line $l$ such that $c \in l$ and
$ab \parallel l$.

\ind Define the plane $P \equiv abc$.

\ind Then $b^* \in ab \liesin P$ and by theorem~2.36(viii) $l \liesin P$.

\ind Choose a point $d_1 \from l$ such that $c \apart d_1$,

\ind and choose a point $d_2$ such that $\B(d_1,c,d_2)$.

\ind Then $d_2 \in l$ and $a,b,b^*,c,d_1,d_2 \in P$.

\ind Since $b \out ac$ theorem~2.17(viii) gives $b \simapart_{ac,P} b^*$.

\ind Since $ab \parallel l$ theorem~2.32 gives $a \out l$,

\ind so $ac \apart l$,

\ind so $ac \meets_c l$,

\ind so $d_1,d_2 \out ac$,

\ind so $d_1 \simapart_{ac,P} d_2$,

\ind so $b^* \simapart_{ac,P} d_1;d_2$.

\ind Choose a point $d$ as $d_1$ or $d_2$, such that $b^* \simapart_{ac,P} d$.

\ind Then $d \in l \liesin P$.

\ind By theorem~5.4(i) $\angle{b^*}ac \cong \angle acd$.

\ind Since $\seg ab \cong \seg ac$ we have $\triangle abc \cong \triangle acb$,

\ind so by theorem~4.24(ii) (side-side-side) $\angle abc \cong \angle acb$.

\ind By theorem~2.37(ii) $a \sim_{dc,P} b$,

\ind so, since $b \simapart_{ac,P} b^* \simapart_{ac,P} d$, theorem~2.24(ii)
gives $a \simapart_{bc,P} d$,

\ind so by theorem~5.4(i) $\angle abc \cong \angle bcd$.

\ind Thus $\angle{b^*}ac \cong \angle acd \equiv \angle acb + \angle bcd
\cong \angle abc + \angle abc \equiv 2 \cdot \angle abc$.

This shows that $\forall^\text{cl} a,b,c\ \forall b^*\ (\seg ab \cong \seg ac
\and \B(b,a,b^*) \imp \angle{b^*}ac \cong 2 \cdot \angle abc)$. \qed }

\theorem 5.18. $\forall P\ \forall a,b,c,d\from P\ (a \apart b \and
\apart\!(b,c,d) \and \seg ab \cong \seg ac \cong \seg ad \and a \sim_{cd,P} b
\imp \angle cad \cong 2\cdot\angle cbd)$

\indentedlayout{

\proof

Consider any plane $P$ and any points $a,b,c,d\from P$ such that $a \apart b$
and $\apart\!(b,c,d)$ and $\seg ab \cong \seg ac \cong \seg ad$ and $a
\sim_{cd,P} b$.

\ind Then $\apart\!(a,b,c,d)$.

\ind By theorem~4.67(iii) $\angle abc$ and $\angle abd$ are acute.~(1)

\ind Choose a point $b^*$ such that $\B(b,a,b^*)$.

\ind Suppose $c,d \out ab$.

\iind Then $c,d \out ab = ab^*$,

\iind so $a,b,c$ and $a,b^*,c$ and $a,b,d$ and $a,b^*,d$ are contralinear.

\iind Also, $c \sim_{ab,P} d \OR c \simapart_{ab,P} d$.

\iind Suppose $c \sim_{ab,P} d$.

\iiind Then $c \sim_{ab^*,P} d$.

\iiind Since $c \sim_{ab,P} d$ and $c \apart d$ and $\seg ac \cong \seg ad$,
theorem~4.15(ii) gives $\seg bc \incong \seg bd$,

\iiind so, since $\seg ab \equiv \seg ab$ and $\seg ac \cong \seg ad$,
theorem~4.25(i) (side-angle-side) gives $\angle bac \incong \angle bad$,

\iiind so by theorem~4.31(i) (supplementary angles) $\angle{b^*}ac \incong
\angle{b^*}ad$,

\iiind so by theorem~5.17 $2\cdot\angle abc \incong 2\cdot\angle abd$,

\iiind so by theorem~4.105(ii) $\angle abc \incong \angle abd$,

\iiind so, since $c \sim_{ab,P} d$, theorem~4.30(iii) gives $bc \apart bd$,

\iiind so $\apart\!(ba,bc,bd)$,

\iiind so by theorem~2.24(i) $a \simapart_{bc,P} d \OR a \simapart_{bd,P} c$.

\iiind Suppose $a \simapart_{bc,P} d$.

\iiiind Then $a,d \out bc$,

\iiiind and by theorem~4.100(i) $\angle abc + \angle cbd = \angle abd$.

\iiiind Also, since $c \sim_{ab,P} d$, $(\angle abc,\angle cbd)$ is
subsupplementary,

\iiiind so by theorem~4.103(i) $\angle cbd \smaller \angle abd$,

\iiiind so by theorem~4.37(vi) $\angle cbd$ is acute,~(2)

\iiiind so by theorem~4.105(v) $(2\cdot\angle abc, 2\cdot\angle cbd)$ is
subsupplementary.~(3)

\iiiind By theorem~4.102(v) $(\angle cbd,\angle cbd)$ is subsupplementary,

\iiiind so by theorem~4.103(i) $\angle cbd \smaller 2\cdot\angle cbd$,

\iiiind so by theorem~4.102(iii) $(2\cdot\angle abc, \angle cbd)$ is
subsupplementary.~(4)

\iiiind Also, by theorem~4.103(i), $\angle abc \smaller abd$,

\iiiind so by theorem~4.105(i) $2\cdot\angle abc \smaller 2\cdot\angle abd$,

\iiiind so by theorem~5.17 $\angle{b^*}ac \smaller \angle{b^*}ad$,

\iiiind so by theorem~4.30(ii) $b^* \simapart_{ac,P} d$,

\iiiind so, since $c \sim_{ab^*,P} d$, this means $(\angle{b^*}ac,\angle cad)$
is subsupplementary,

\iiiind but by theorem~5.17 $\angle{b^*}ac \cong 2\cdot\angle abc$,

\iiiind so by theorem~4.102(iii) $(2\cdot\angle abc,\angle cad)$ is
subsupplementary.~(5)

\iiiind Moreover,
$$\eqqalign\quad{
&2\cdot\angle abc + \angle cad &\cr
&\cong \angle{b^*}ac + \angle cad &\text{by theorem~5.17, theorem~4.100(ii)}\cr
&= \angle{b^*}ad &\text{by theorem~4.100(i)}\cr
&\cong 2\cdot\angle abd &\text{by theorem~5.17}\cr
&\cong 2\cdot(\angle abc + \angle cbd) &\text{by theorem~4.100(i),
theorem~4.105(ii)}\cr
&\cong 2\cdot\angle abc + 2\cdot\angle cbd &\text{by theorem~4.105(iv)
and (1),(2),(4),}\cr
}$$

\iiiind so, using (5) and (3), theorem~4.103(iii) gives $\angle cad \cong
2\cdot\angle cbd$.

\iiind This shows that $a \simapart_{bc,P} d \imp \angle cad \cong 2\cdot\angle
cbd$.

\iiind Similarly $a \simapart_{bd,P} c \imp \angle cad \cong 2\cdot\angle cbd$.

\iiind Thus in each case $\angle cad \cong 2\cdot\angle cbd$.

\iind This shows that $c \sim_{ab,P} d \imp \angle cad \cong 2\cdot\angle cbd$.

\iind Suppose $c \simapart_{ab,P} d$.

\iiind Then $c \simapart_{ab^*,P} d$.

\iiind Also, theorem~4.107(iii) gives $b \simapart_{ac,P} d \OR b
\simapart_{ad,P} c$,

\iiind whereas theorem~2.24(iii) gives $b \simapart_{ac,P} d \iff b
\simapart_{ad,P} c$,

\iiind so in fact $b \simapart_{ac,P} d \and b \simapart_{ad,P} c$.

\iiind Now, $c \out ab = ab^*$, so $b,b^* \out ac$,

\iiind so $b^* \simapart_{ac,P} b \simapart_{ac,P} d$.

\iiind Thus $(\angle ca{b^*},\angle{b^*}ad)$ is subsupplementary,

\iiind so by theorem~5.17 and theorem~4.102(iii) $(2\cdot\angle cba,2\cdot\angle
abd)$ is subsupplementary.

\iiind Since $\angle abd$ is acute, by theorem~4.102(v) $(\angle abd,\angle
abd)$ is subsupplementary,

\iiind so by theorem~4.103(i) $\angle abd \smaller 2\cdot\angle abd$,

\iiind so by theorem~4.102(iii) $(2\cdot\angle cba,\angle abd)$ is
subsupplementary.~(6)

\iiind Then
$$\eqqalign\quad{
\angle cad &= \angle ca{b^*} + \angle{b^*}ad &\text{by theorem~4.100(i)}\cr
&\cong 2\cdot\angle cba + 2\cdot\angle abd
&\text{by theorem~5.17, theorem~4.100(ii,iii)}\cr
&\cong 2\cdot(\angle cba + \angle abd)
&\text{by theorem~4.105(iv), using (1),(6)}\cr
&\cong 2\cdot\angle cbd &\text{by theorem~4.100(i), theorem~4.105(ii).}\cr
}$$

\iind This shows that $c \simapart_{ab,P} d \imp \angle cad \cong 2\cdot\angle
cbd$.

\iind Thus in both cases $\angle cad \cong 2\cdot\angle cbd$.

\ind This shows that $c,d \out ab \imp \angle cad \cong 2\cdot\angle cbd$.~(7)

\ind Suppose $c \in ab$ and $d \out ab$.

\iind Since $b \apart c$ and $\seg ab \cong \seg ac$, theorem~4.3(i) gives
$\B(b,a,c)$,

\iind so $b^* \sim_a c$ and $a \sim_b c$,

\iind so
$$\hskip-7pt\eqqalign\ {
\angle cad &= \angle{b^*}ad &\text{by theorem~2.62(iv), since $b^* \sim_a
c$}\cr
&\cong 2\cdot\angle abd &\text{by theorem~5.17}\cr
&\cong 2\cdot\angle cbd
&\text{by theorem~4.105(ii) and theorem~2.62(iv), since $a \sim_b c$.}\cr
}$$

\ind This shows that $c \in ab \and d \out ab \imp \angle cad \cong
2\cdot\angle cbd$.~(8)

\ind Similarly $c \out ab \and d \in ab \imp \angle cad \cong 2\cdot\angle
cbd$.~(9)

\ind Suppose $c,d \in ab$.

\iind Since $b \apart c,d$ and $\seg ab \cong \seg ac,\seg ad$, theorem~4.3(i)
gives $\B(b,a,c)$ and $\B(b,a,d)$,

\iind so $c \sim_a d$,

\iind so by theorem~4.3(iv) $c = d$,

\iind contrary to hypothesis.

\ind This shows that $\NOT(c,d \in ab)$.~(10)

\ind Applying theorem~0.1 twice to (7), (8), (9) and (10), $\angle cad \cong
2\cdot\angle cbd$.

This shows that $\forall P\ \forall a,b,c,d\from P\ (a \apart b \and
\apart\!(b,c,d) \and \seg ab \cong \seg ac \cong \seg ad \and a \sim_{cd,P} b
\imp \angle cad \cong 2\cdot\angle cbd)$. \qed }

\theorem 5.19.

\item{(i)} $\forall P\ \forall a,b,c,d\from P\ (b \apart c,d \and
\B(c,a,d) \and \seg ab \cong \seg ac \cong \seg ad \imp \angle cbd \isright)$

\item{(ii)} $\forall P\ \forall a\from P\ \forall^\text{cl} b,c,d\from P\
(\B(c,a,d) \and \seg ab \longer \seg ac \cong \seg ad \imp \angle cbd \acute)$

\item{(iii)} $\forall P\ \forall a\from P\ \forall^\text{cl} b,c,d\from P\
(\B(c,a,d) \and \seg ab \shorter \seg ac \cong \seg ad \imp \angle cbd \obtuse)$

\item{(iv)} $\forall P\ \forall a,b,c,d\from P\ (b \apart c,d \and
\B(c,a,d) \and \seg ac \cong \seg ad \and \angle cbd \isright \imp \seg ab
\cong \seg ac)$

\indentedlayout{

\proof

(i)

Consider any plane $P$ and any points $a,b,c,d\from P$ such $b \apart c,d$ and
$\B(c,a,d)$ and $\seg ab \cong \seg ac \cong \seg ad$.

\ind Then $\seg ab$ is positive, so $\apart\!(a,b,c,d)$.

\ind Choose a point $b^*$ such that $\B(b,a,b^*)$.

\ind Then $b^* \in ab \liesin P$.

\ind By theorem~4.107(i) $b,c,d$ are contralinear,

\ind so $b \out cd = ac = ad$,

\ind so $c,d \out ab = ab^*$,

\ind so $a,b^*,c$ and $a,b^*,d$ are contralinear,

\ind and $c \simapart_{ab,P} d$ and $c \simapart_{ab^*,P} d$.

\ind By theorem~4.67(iii) $\angle cba$ and $\angle abd$ are acute,

\ind so by theorem~4.102(vii) $(\angle abd,\angle abd)$ is subsupplementary,

\ind so by theorem~4.103(i) and theorem~5.17 $\angle abd \smaller \angle abd +
\angle abd \equiv 2\cdot\angle abd \cong \angle{b^*}ad \cong \angle da{b^*}$,

\ind so by definition~(e) $(\angle ca{b^*}, \angle abd)$ is subsupplementary,

\ind so by theorem~5.17 and theorem~4.102(iii) $(2\cdot\angle cba,\angle abd)$
is subsupplementary.

\ind Hence
$$\eqqalign\quad{
\angle cad &= \angle ca{b^*} + \angle{b^*}ad &\text{by theorem~4.100(i)}\cr
&\cong 2\cdot\angle cba + 2\cdot\angle abd &\text{by theorem~5.17}\cr
&\cong 2\cdot(\angle cba + \angle abd) &\text{by theorem~4.105(iv)}\cr
&\cong 2\cdot\angle cbd &\text{by theorem~4.100(i) and theorem~4.105(ii),}\cr
}$$

\ind so by theorem~4.106(ii) $\angle cbd$ is right.

This shows that $\forall P\ \forall a,b,c,d\from P\ (b \apart c,d \and \B(c,a,d)
\and \seg ab \cong \seg ac \cong \seg ad \imp \angle cbd \isright)$.

\medbreak

(ii)

Consider any plane $P$ and any points $a,b,c,d\from P$ such that $b,c,d$ are
contralinear and $\B(c,a,d)$ and $\seg ab \longer \seg ac \cong \seg ad$.

\ind Then $\seg ab,\seg ac$ are positive, so $a \apart b,c$,

\ind so by theorem~4.3(iv) choose a point $b'$ such that $b \sim_a b'$ and
$\seg ac \cong \seg a{b'}$.

\ind Then $b' \in ab \liesin P$.

\ind Also, $\seg ab \longer \seg ac \cong \seg a{b'}$,

\ind so by theorem~4.3(v) $\B(a,b',b)$.

\ind Also, $b \out cd = ac = ad$, so $c,d \out ab$,

\ind so $c,d \apart b'$,

\ind and by theorem~4.33(iii) $\angle abc \smaller \angle a{b'}c$ and $\angle
abd \smaller a{b'}d$.

\ind By theorem~4.67(iii) $\angle a{b'}c$ and $\angle a{b'}d$ are acute,

\ind so by theorem~4.37(vi) $\angle abc$ and $\angle abd$ are acute.

\ind so by theorem~4.102(v) $(\angle abc,\angle abd)$, $(\angle a{b'}c,\angle
abd)$ and $(\angle a{b'}c,\angle a{b'}d)$ are subsupplementary.

\ind Now, since $c,d \out ab$ we have $c \simapart_{ab,P} d$, i.e.,
$c \simapart_{ab',P} d$,

\ind so
$$\eqqalign\quad{
\angle cbd &= \angle cba + \angle abd &\text{by theorem~4.100(i)}\cr
&\cong \angle abc + \angle abd &\text{by theorem~4.100(ii)}\cr
&\smaller \angle a{b'}c + \angle abd &\text{by theorem~4.103(ii)}\cr
&\smaller \angle a{b'}c + \angle a{b'}d
&\text{by theorem~4.103(ii) and theorem~4.101}\cr
&\cong \angle c{b'}a + \angle a{b'}d &\text{by theorem~4.103(ii)}\cr
&= \angle c{b'}d &\text{by theorem~4.100(i);}\cr
}$$

\ind and by part~(i) $\angle c{b'}d$ is right,

\ind so by theorem~4.37(i) $\angle cbd$ is acute.

This shows that $\forall P\ \forall a\from P\ \forall^\text{cl} b,c,d\from P\
(\B(c,a,d) \and \seg ab \longer \seg ac \cong \seg ad \imp \angle cbd \acute)$.

\medbreak

(iii)

Consider any plane $P$ and any points $a,b,c,d\from P$ such that $b,c,d$ are
contralinear and $\B(c,a,d)$ and $\seg ab \shorter \seg ac \cong \seg ad$.

\ind Then $b \out cd$ and $a \in cd$, so $b \apart a$,

\ind so by theorem~4.3(iv) choose a point $b'$ such that $b \sim_a b'$ and
$\seg ac \cong \seg a{b'}$.

\ind Then $b' \in ab \liesin P$.

\ind Also, $\seg ab \shorter \seg ac \cong \seg a{b'}$,

\ind so by theorem~4.3(v) $\B(a,b,b')$.

\ind Also, $b \out cd = ac = ad$, so $c,d \out ab$,

\ind so $c,d \apart b'$ and $c \simapart_{ab,P} d$, i.e., $c
\simapart_{ab',P} d$,

\ind and by theorem~4.33(iii) $\angle abc \bigger \angle a{b'}c$ and $\angle
abd \bigger a{b'}d$.

\ind Since $d \out bc$ and $\B(c,a,d)$, theorem~2.17(vii) gives $a \sim_{bc,P}
d$,

\ind so $(\angle cba,\angle abd)$ is subsupplementary,

\ind so by theorem~4.102(iii) $(\angle abc,\angle abd)$ is subsupplementary,

\ind so by theorem~4.102(iii) $(\angle abc,\angle a{b'}d)$ and $(\angle
a{b'}c,\angle a{b'}d)$ are subsupplementary.

\ind Thus
$$\eqqalign\quad{
\angle c{b'}d &= \angle c{b'}a + \angle a{b'}d
&\text{by theorem~4.100(i)}\cr
&\cong \angle a{b'}c + \angle a{b'}d
&\text{by theorem~4.19(i) and theorem~4.100(ii)}\cr
&\smaller \angle abc + \angle abd
&\text{by theorem~4.103(ii) and theorem~4.101}\cr
&\cong \angle cba + \angle abd
&\text{by theorem~4.19(i) and theorem~4.100(ii)}\cr
&= \angle cbd &\text{by theorem~4.100(i);}\cr
}$$

\ind and by part~(i) $\angle c{b'}d$ is right,

\ind so by theorem~4.37(ii) $\angle cbd$ is obtuse.

This shows that $\forall P\ \forall a\from P\ \forall^\text{cl} b,c,d\from P\
(\B(c,a,d) \and \seg ab \shorter \seg ac \cong \seg ad \imp \angle cbd
\obtuse)$.

\medbreak

(iv)

Consider any plane $P$ and any points $a,b,c,d\from P$ such that $b \apart c,d$
and $\B(c,a,d)$ and $\seg ac \cong \seg ad$ and $\angle cbd$ is right.

\ind By theorem~4.37(xv) $b,c,d$ are contralinear,

\ind but by theorem~4.37(v) $\angle cbd$ is not acute or obtuse,

\ind so by parts~(ii,iii) $\seg ab \cong \seg ac$.

This shows that $\forall P\ \forall a,b,c,d\from P\ (b \apart c,d \and \B(c,a,d)
\and \seg ac \cong \seg ad \and \angle cbd \isright \imp \seg ab \cong \seg
ac)$. \qed }

\theorem 5.20.

\item{(i)} $\forall P\ \forall a,b,c,d\from P\ (c \apart d \and \seg ab \cong
\seg ac \cong \seg ad \and a \sim_{cd,P} b \imp \angle cbd \acute)$

\item{(ii)} $\forall P\ \forall a,b,c,d\from P\ (c \apart d \and \seg ab \cong
\seg ac \cong \seg ad \and a \simapart_{cd,P} b \imp \angle cbd \obtuse)$

\indentedlayout{

\proof

Consider any plane $P$ and any points $a,b,c,d\from P$ such that $c \apart d$
and $\seg ab \cong \seg ac \cong \seg ad$.

\ind Suppose $a,b \out cd$.

\iind By theorem~4.38 choose the midpoint $e$ of $c$ and $d$, giving $\B(c,e,d)$
and $\seg ec \cong \seg ed$.

\iind Then $e \in cd \liesin P$ and $a \apart e$,

\iind so choose a point $a^*$ such that $\B(a,e,a^*)$ and $\seg ea \cong \seg
e{a^*}$.

\iind Then $a^* \in ae \liesin P$.

\iind By theorem~4.47 choose the mediator plane $Q$ of $a$ and $a^*$, giving
$e \in Q$ and $a \simapart_Q a^*$,

\iind so $a \out Q$, so $P \apart Q$.

\iind By theorem~4.32(i) (opposite angles) $\angle{a^*}ec \cong \angle aed$,

\iind so by theorem~4.25(ii) (side-angle-side) $\triangle{a^*}ec \cong \triangle
aed$, i.e., $\seg{a^*}c \cong \seg ad \cong \seg ac$,

\iind so $c \in Q$,

\iind so $cd = ec \liesin Q$,

\iind so $P \meets_{cd} Q$.

\iind Suppose $a \sim_{cd,P} b$.

\iiind Then by theorem~2.16(ii) $a \sim_Q b$,

\iiind so by theorem~4.47(iii) $\seg{a^*}b \longer \seg ab \cong \seg ac \cong
\seg{a^*}c$,

\iiind so by axiom~4.7 $\seg eb \longer \seg ec \OR \seg ab \shorter \seg ac$,

\iiind so in fact $\seg eb \longer \seg ec \cong \seg ed$,

\iiind so by theorem~5.19(ii) $\angle cbd$ is acute.

\iind This shows that $a \sim_{cd,P} b \imp \angle cbd \acute$.

\iind Suppose $a \simapart_{cd,P} b$.

\iiind Then by theorem~2.16(ii) $a \simapart_Q b$,

\iiind so by theorem~4.47(iv) $\seg{a^*}b \shorter \seg ab \cong \seg ac \cong
\seg{a^*}c$,

\iiind so by axiom~4.7 $\seg eb \shorter \seg ec \OR \seg ab \longer \seg ac$,

\iiind so in fact $\seg eb \shorter \seg ec \cong \seg ed$,

\iiind so by theorem~5.19(iii) $\angle cbd$ is obtuse.

\iind This shows that $a \simapart_{cd,P} b \imp \angle cbd \obtuse$.

\ind This shows that $a,b \out cd \imp (a \sim_{cd,P} b \imp \angle cbd
\acute)$
\newline
and $a,b \out cd \imp (a \simapart_{cd,P} b \imp \angle cbd \obtuse)$.

\ind But $a \sim_{cd,P} b \imp a,b \out cd$ and $a \simapart_{cd,P} b \imp a,b
\out cd$,

\ind so our conclusions simplify to $a \sim_{cd,P} b \imp \angle cbd \acute$
and $a \simapart_{cd,P} b \imp \angle cbd \obtuse$.

This shows that $\forall P\ \forall a,b,c,d\from P\ (c \apart d \and \seg ab
\cong \seg ac \cong \seg ad \and a \sim_{cd,P} b \imp \angle cbd \acute)$ and
$\forall P\ \forall a,b,c,d\from P\ (c \apart d \and \seg ab \cong \seg ac \cong
\seg ad \and a \simapart_{cd,P} b \imp \angle cbd \obtuse)$. \qed }

\theorem 5.21.

\item{(i)} $\forall^\text{cl} a,b,c\ (\angle abc,\angle bca) \subsupp$

\item{(ii)} $\forall^\text{cl} a,b,c\ (\angle abc + \angle cab) + \angle bca =
\angle abc + (\angle cab + \angle bca) \cong \full$

\item{(iii)} $\forall^\# a,b,c\ (\angle acb \isright \imp \angle bac, \angle
abc \acutes \and \angle bac + \angle abc \cong \angle acb)$

\item{(iv)} $\forall\angle abc,\angle def\ (\angle abc,\angle def \areright
\imp \angle abc + \angle def \cong \full)$

\medskip\f
(Recall that $\full$ is an arbitrary full angle.)

\indentedlayout{

\proof

(i)

Consider any contralinear points $a,b,c$.

\ind Define the plane $P \equiv abc$.

\ind By theorem~5.14(i) choose points $d,e \apart b$ such that $\B(a,b,e)$ and
$a \simapart_{bc,P} d$ and $c \simapart_{bd,P} e$ and $\angle bac \cong \angle
dbe$ and $\angle bca \cong \angle cbd$.

\ind Since $e \out bd$ theorem~2.17(viii) gives $a \simapart_{bd,P} e$,

\ind so $a \simapart_{bd,P} e \simapart_{bd,P} c$, i.e., $a \sim_{bd,P} c$.

\ind Together with $a \simapart_{bc,P} d$ and $\angle bca \cong \angle cbd$,
this verifies that $(\angle abc, \angle bca)$ is subsupplementary.

This shows that $\forall^\text{cl} a,b,c\ (\angle abc,\angle bca) \subsupp$.

\medbreak

(ii)

Consider any contralinear points $a,b,c$.

\ind Define the plane $P \equiv abc$.

\ind By theorem~5.14(i) choose points $d,e \apart b$ such that $\B(a,b,e)$ and
$a \simapart_{bc,P} d$ and $c \simapart_{bd,P} e$ and $\angle bac \cong \angle
dbe$ and $\angle bca \cong \angle cbd$.

\ind Since $\B(a,b,e)$ and $a \out bc$, theorem~2.17(viii) gives $a
\simapart_{bc,P} e$.

\ind By theorem~4.100(ii,iii,i) $\angle bca + \angle cab \cong \angle cbd +
\angle dbe = \angle cbe$,

\ind so by theorem~4.100(iv,i) $\angle abc + (\angle bca + \angle cab)
= \angle abc + \angle cbe = \angle abe$.

\ind Since $\B(a,b,e)$ and $e \out bd$, theorem~2.17(viii) gives $a
\simapart_{bd,P} e$.

\ind By theorem~4.100(iv,i) $\angle abc + \angle bca =
\angle abc + \angle cbd = \angle abd$,

\ind so by theorem~4.100(iv,i) $(\angle abc + \angle bca) + \angle cab =
\angle abd + \angle dbe = \angle abe$.

\ind Thus by theorem~4.21(ii) (full angles) $\angle abc + (\angle bca + \angle
cab) = (\angle abc + \angle bca) + \angle cab = \angle abe \cong \full$.

This shows that $\forall^\text{cl} a,b,c\ \angle abc + (\angle bca + \angle cab)
= (\angle abc + \angle bca) + \angle cab \cong \full$.

\medbreak

(iii)

Consider any separate points $a,b,c$ such that $\angle acb$ is right.

\ind By theorem~4.37(xv) $a,b,c$ are contralinear.

\ind Choose the plane $P \equiv abc$.

\ind By theorem~4.44 choose the line $l$ such that $l \liesin P$ and $bc
\perp_b l$.

\ind Since $b \out ac$ and $b \in l$, we have $ac \apart l$,

\ind so by theorem~4.59(i) $ac \parallel l$.

\ind Choose a point $g_1\from l$ such that $b \apart g_1$.

\ind Choose a point $g_2$ such that $\B(g_1,b,g_2)$.

\ind Note that $g_1 \in l \liesin P$ and $g_2 \in bg_1 = l \liesin P$.

\ind Since $ac \parallel l$ we have $a \out l = bg_1=bg_2$,

\ind so $g_1,g_2 \out ab$,

\ind so $g_1 \simapart_{ab,P} g_2$,

\ind so, since $c \out ab$, we have $c \simapart_{ab,P} g_1;g_2$,

\ind so choose a point $g$ as $g_1$ or $g_2$ such that $c \simapart_{ab,P} g$.

\ind Then $g \in l \liesin P$,

\ind so $\angle gbc$ is right.

\ind By theorem~5.4(i) $\angle bac \cong \angle abg \cong \angle gba$,

\ind so
$$\eqqalign\quad{
\angle bac + \angle abc
&\cong \angle gba + \angle abc &\text{by theorem~4.100(ii)}\cr
&= \angle gbc &\text{by theorem~4.100(i)}\cr
&\cong \angle acb &\text{since both angles are right.}\cr
}$$

\ind Moreover, by part~(i) $(\angle bac, \angle abc)$ is subsupplementary,

\ind so by theorem~4.103(i) $\angle bac, \angle abc \prec \angle bac + \angle
abc \cong \angle acb$,

\ind so by theorem~4.37(i) $\angle bac$ and $\angle abc$ are acute.

This shows that $\forall^\# a,b,c\ (\angle acb \isright \imp \angle bac, \angle
abc \acutes \and \angle bac + \angle abc \cong \angle acb)$.

\medbreak

(iv)

Consider any right angles $\angle abc$ and $\angle def$.

\ind By axiom~4.2 choose a point $a^*$ such that $\B(a,b,a^*)$ and $\seg ef
\cong \seg b{a^*}$.

\ind By theorem~4.37(iii) $\angle cb{a^*} \cong \angle{a^*}bc \cong \angle abc
\cong \angle def$.

\ind By theorem~4.37(xv) $a,b,c$ are contralinear, so $a^* \in ab \liesin abc$
and $c \out ab = a^*b$,

\ind so $a,a^* \out bc$,

\ind so $a \simapart_{bc,abc} a^*$,

\ind so
$$\eqqalign\quad{
\angle abc + \angle def
&= \angle abc + \angle cb{a^*} &\text{by theorem~4.100(iv)} \cr
&= \angle ab{a^*} &\text{by theorem~4.100(i)} \cr
&\cong \full &\text{by theorem~4.21(ii) (full angles).}\cr
}$$

This shows that $\forall\angle abc,\angle def\ (\angle abc,\angle def \areright
\imp \angle abc + \angle def \cong \full)$. \qed }

\theorem 5.22.

\item{(i)} $\forall P\ \forall a,b,b^*,c,d\from P\ (c \apart d \and \seg
ab \cong \seg a{b^*},\seg ac,\seg ad \and \B(b,a,b^*) \and b \simapart_{cd,P}
b^* \imp \angle cbd + \angle c{b^*}d \cong \full)$

\item{(ii)} $\forall P\ \forall a,b_1,b_2,c,d\from P\ (c \apart d \and \seg
a{b_1} \cong \seg a{b_2},\seg ac,\seg ad \and b_1 \simapart_{cd,P} b_2 \imp
\angle c{b_1}d + \angle c{b_2}d \cong \full)$

\item{(iii)} $\forall P\ \forall a,b_1,b_2,c,d\from P\ (c \apart d \and \seg
a{b_1} \cong \seg a{b_2},\seg ac,\seg ad \and b_1 \sim_{cd,P} b_2 \imp \angle
c{b_1}d \cong \angle c{b_2}d)$

\indentedlayout{

\proof

(i)

Consider any plane $P$ and any points $a,b,b^*,c,d\from P$ such that $c \apart
d$ and $\seg ab \cong \seg a{b^*},\seg ac,\seg ad$ and $\B(b,a,b^*)$ and $b
\simapart_{cd,P} b^*$.

\ind Then $b,b^* \apart c,d$,

\ind so by theorem~5.19(i) $\angle bc{b^*}$ and $\angle bd{b^*}$ are right,

\ind so by theorem~5.21(iii) $\angle abc + \angle a{b^*}c \cong
\angle{b^*}bc + \angle b{b^*}c \cong
\angle bc{b^*}$,

\ind and $\angle abd + \angle a{b^*}d
\cong \angle{b^*}bd + \angle b{b^*}d
\cong \angle bd{b^*}$.

\ind By theorem~4.107(vi) $c \simapart_{bb^*,P} d$, i.e., $c \simapart_{ab,P}
d$ and $c \simapart_{ab^*,P} d$,

\ind so by theorem~4.100(i) $\angle cbd = \angle cba + \angle abd \cong \angle
abc + \angle abd$

\ind and $\angle c{b^*}d = \angle c{b^*}a + \angle a{b^*}d \cong \angle
a{b^*}c + \angle a{b^*}d \cong \angle a{b^*}d + \angle a{b^*}c$.

\ind By theorem~4.67(iii) $\angle abc$, $\angle abd$, $\angle a{b^*}c$,
$\angle a{b^*}d$ are acute,

\ind so by theorem~4.102(v) any pair of these angles is subsupplementary.

\ind Since $\angle abd+\angle a{b^*}d$ is right, theorem~4.102(iii) says
that $(\angle abd+\angle a{b^*}d, \angle a{b^*}c)$ is subsupplementary,

\ind so by theorem~4.103(iv) $(\angle abd, \angle a{b^*}d + \angle a{b^*}c)$
is subsupplementary.

\ind By theorem~4.102(iii,viii) $(\angle a{b^*}c, \angle bd{b^*})$ is
subsupplementary.

\ind Therefore
$$\eqqalign\quad{
&\angle cbd + \angle c{b^*}d &\cr
&\cong (\angle abc + \angle abd) + (\angle a{b^*}d + \angle a{b^*}c)
&\text{by theorem~4.100(ii,iii)}\cr
&= \angle abc + (\angle abd + (\angle a{b^*}d + \angle a{b^*}c))
&\text{by theorem~4.104}\cr
&= \angle abc + ((\angle abd + \angle a{b^*}d) + \angle a{b^*}c)
&\text{by theorem~4.104, theorem~4.100(iv)}\cr
&= \angle abc + (\angle bd{b^*} + \angle a{b^*}c)
&\text{by theorem~4.100(ii,iv)}\cr
&= \angle abc + (\angle a{b^*}c + \angle bd{b^*})
&\text{by theorem~4.101, theorem~4.100(iv)}\cr
&= (\angle abc + \angle a{b^*}c) + \angle bd{b^*}
&\text{by theorem~4.104}\cr
&\cong \angle bc{b^*} + \angle bd{b^*}
&\text{by theorem~4.100(ii)}\cr
&\cong \full &\text{by theorem~5.21(iv).}\cr
}$$

This shows that $\forall P\ \forall a,b,b^*,c,d\from P\ (c \apart d \and \seg ab
\cong \seg a{b^*},\seg ac,\seg ad \and \B(b,a,b^*) \and {b \simapart_{cd,P} b^*}
\imp \angle cbd + \angle c{b^*}d \cong \full)$.

\medbreak

(ii)

Consider any plane $P$ and any points $a,b_1,b_2,c,d\from P$ such that $c \apart
d$ and $\seg a{b_1} \cong \seg a{b_2},\seg ac,\seg ad$ and $b_1 \simapart_{cd,P}
b_2$.

\ind Suppose $a \out cd$.

\iind Then $a \apart c$, so $a \apart b_1,b_2,d$.

\iind Also $a \sim_{cd,P} b_1;b_2$.

\iind Suppose $a \sim_{cd,P} b_1$.

\iiind Then $a \simapart_{cd,P} b_2$.

\iiind By axiom~4.2 choose a point $b_2^*$ such that $\B(b_2^*,a,b_2)$ and
$\seg a{b_2^*} \cong \seg a{b_2}$.

\iiind Then $b_2^* \in ab_2 \liesin P$.

\iiind so by theorem~4.107(iv) $b_2^* \simapart_{cd,P} b_2 \simapart_{cd,P} a$,

\iiind so, since $\apart\!(b_1,c,d)$ and $\apart\!(b_2^*,c,d)$, theorem~5.18
gives $2\cdot\angle c{b_1}d \cong \angle cad \cong 2\cdot\angle c{b_2^*}d$.

\iiind By theorem~5.20(i) $\angle c{b_1}d$ and $\angle c{b_2^*}d$ are acute,

\iiind so by theorem~4.105(iii) $\angle c{b_1}d \cong \angle c{b_2^*}d$,

\iiind so
$$\eqqalign\quad{
\angle c{b_1}d + \angle c{b_2}d
&\cong \angle c{b_2^*}d + \angle c{b_2}d &\text{by theorem~4.100(ii)}\cr
&\cong \full &\text{by part~(i).}\cr
}$$

\iind This shows that $a \sim_{cd,P} b_1 \imp \angle c{b_1}d + \angle c{b_2}d
\cong \full$.

\iind Similarly $a \sim_{cd,P} b_2 \imp \angle c{b_1}d + \angle c{b_2}d \cong
\full$.

\iind Thus $\angle c{b_1}d + \angle c{b_2}d \cong \full$.

\ind This shows that $a \out cd \imp \angle c{b_1}d + \angle c{b_2}d \cong
\full$.

\ind Suppose $a \in cd$.

\iind Then by theorem~4.38(i) (midpoints) $\B(c,a,d)$.

\iind Since $b_1,b_2 \apart c,d$ theorem~5.19(i) says that $\angle c{b_1}d$ and
$\angle c{b_2}d$ are right,

\iind so by theorem~5.21(iv) $\angle c{b_1}d + \angle c{b_2}d \cong \full$.

\ind This shows that $a \in cd \imp \angle c{b_1}d + \angle c{b_2}d \cong
\full$.

\ind Hence by theorem~0.1 $\angle c{b_1}d + \angle c{b_2}d \cong \full$.

This shows that $\forall P\ \forall a,b_1,b_2,c,d\from P\ (c \apart d \and \seg
a{b_1} \cong \seg a{b_2},\seg ac,\seg ad \and b_1 \simapart_{cd,P} b_2 \imp
\angle c{b_1}d + \angle c{b_2}d \cong \full)$.

\medbreak

(iii)

Consider any plane $P$ and any points $a,b_1,b_2,c,d\from P$ such that $c \apart
d$ and $\seg a{b_1} \cong \seg a{b_2},\seg ac,\seg ad$ and $b_1 \sim_{cd,P}
b_2$.

\ind Thus $b_1,c,d$ and $b_2,c,d$ are contralinear, so $\apart\!(b_1,c,d)$ and
$\apart\!(b_2,c,d)$.

\ind Suppose $a \out cd$.

\iind Then $a \sim_{cd,P} b_1,b_2 \OR a \simapart_{cd,P} b_1,b_2$.

\iind Suppose $a \sim_{cd,P} b_1,b_2$.

\iiind By theorem~5.18, $2\cdot\angle c{b_1}d \cong \angle cad \cong
2\cdot\angle c{b_2}d$,

\iiind and by theorem~5.20(i) $\angle c{b_1}d$ and $\angle c{b_2}d$ are acute,

\iiind so by theorem~4.105(iii) $\angle c{b_1}d \cong \angle c{b_2}d$.

\iind This shows that $a \sim_{cd,P} b_1,b_2 \imp \angle c{b_1}d \cong \angle
c{b_2}d$.

\iind Suppose $a \simapart_{cd,P} b_1,b_2$.

\iiind By axiom~4.2 choose a point $b_2^*$ such that $\B(b_2,a,b_2^*)$ and
$\seg a{b_2} \cong \seg a{b_2^*}$.

\iiind By theorem~4.107(iv) $b_2^* \simapart_{cd,P} b_2 \sim_{cd,P} b_1
\simapart_{cd,P} a$,

\iiind so $b_2^*,c,d$ are contralinear,

\iiind and by part~(ii) $\angle c{b_1}d + \angle c{b_2^*}d \cong \full \cong
\angle c{b_2}d + \angle c{b_2^*}d$,

\iiind so by theorem~4.103(v) $\angle c{b_1}d \cong \angle c{b_2}d$.

\iind This shows that $a \simapart_{cd,P} b_1,b_2 \imp \angle c{b_1}d \cong
\angle c{b_2}d$.

\iind Thus in both cases $\angle c{b_1}d \cong \angle c{b_2}d$.

\ind This shows that $a \out cd \imp \angle c{b_1}d \cong \angle c{b_2}d$.

\ind Suppose $a \in cd$.

\iind By theorem~4.38(i) (midpoints) $\B(c,a,d)$,

\iind so by theorem~5.19(i) $\angle c{b_1}d$ and $\angle c{b_2}d$ are right,

\iind so by theorem~4.37(iii) $\angle c{b_1}d \cong \angle c{b_2}d$.

\ind This shows that $a \in cd \imp \angle c{b_1}d \cong \angle c{b_2}d$.

\ind Hence by theorem~0.1 $\angle c{b_1}d \cong \angle c{b_2}d$.

This shows that $\forall P\ \forall a,b_1,b_2,c,d\from P\ (c \apart d \and \seg
a{b_1} \cong \seg a{b_2},\seg ac,\seg ad \and b_1 \sim_{cd,P} b_2 \imp \angle
c{b_1}d \cong \angle c{b_2}d)$. \qed }

\subhead{5.4. Orthogonal and orthonormal coordinate frames}
This section unifies the treatment of (affine) coordinate frames in \S3.8 with
the treatment of orthogonal and orthonormal coordinate frames in \S4.5.

\theorem 5.23.

\item{(i)} Any orthogonal coordinate frame (as defined in \S4.5) is a
coordinate frame (as defined in \S3.8).

\item{(ii)} For any orthogonal coordinate frame $(a,b_1,b_2,b_3)$, and any
point $c$, the planes $Q_1,Q_2,Q_3$ and lines $m_1,m_2,m_3$ provided by
theorem~3.60 are the same as the ones provided by theorem~4.78.

\indentedlayout{

\proof

(i)

Consider any orthogonal coordinate frame $(a,b_1,b_2,b_3)$.

\ind By theorem~4.77(ii) the points $a,b_1,b_2,b_3$ are contraplanar,

\ind so $(a,b_1,b_2,b_3)$ is a coordinate frame.

This shows that any orthogonal coordinate frame is a coordinate frame.

\medbreak

(ii)

Consider any orthogonal coordinate frame $(a,b_1,b_2,b_3)$.

\ind Consider any point $c$.

\iind Construct the planes $Q_1,Q_2,Q_3$ and the lines $m_1,m_2,m_3$ as in
theorem~3.60.

\iind Then $P_1 \perp l_1$ and $P_1 \preparallel Q_1$,

\iind so by theorem~5.8(i) $Q_1 \perp l_1$,

\iind and similarly $Q_2 \perp l_2$ and $Q_3 \perp l_3$,

\iind so, since $c \in Q_1,Q_2,Q_3$, by theorem~4.64(i) the planes $Q_1,Q_2,Q_3$
must be the ones provided by theorem~4.78.

\iind Also $P_1 \perp l_1$ and $l_1 \preparallel m_1$,

\iind so by theorem~5.9(i) $P_1 \perp m_1$,

\iind and similarly $P_2 \perp m_2$ and $P_3 \perp m_3$,

\iind so, since $c \in m_1,m_2,m_3$, by theorem~4.63 the lines $m_1,m_2,m_3$
must be the ones provided by theorem~4.78.

\ind This shows that the planes $Q_1,Q_2,Q_3$ and lines $m_1,m_2,m_3$ provided
by theorem~3.60 are the same as the ones provided by theorem~4.78.

This proves part~(ii). \qed }

\theorem 5.24. For any orthogonal coordinate frame $(a,b_1,b_2,b_3)$, and any
point $c$, if $Q_1,Q_2,Q_3, \allowbreak m_1, \allowbreak m_2, \allowbreak m_3$
are the planes and lines given by theorem~3.60 and theorem~4.78 then

\item{(i)} $m_1 \perp_c m_2$ and $m_1 \perp_c m_2$ and $m_2 \perp_c m_3$,

\item{(ii)} $Q_1 \perp_c m_1$ and $Q_2 \perp_c m_2$ and $Q_3 \perp_c m_3$,

\item{(iii)} $Q_1 \perp_{m_2} Q_3$ and $Q_2 \perp_{m_3} Q_1$ and $Q_3
\perp_{m_1} Q_2$.

\indentedlayout{

\proof

Consider any orthogonal coordinate frame $(a,b_1,b_2,b_3)$, with coordinate axes
$l_1,l_2,l_3$ and coordinate planes $P_1,P_2,P_3$, and any point $c$.

\ind (ii) (We shall prove (ii) before (i).)

\ind Since $Q_1 \perp l_1 \preparallel m_1$ theorem~5.9(i) gives $Q_1 \perp
m_1$.

\ind But $c \in Q_1,m_1$, so in fact $Q_1 \perp_c m_1$.

\ind Similarly $Q_2 \perp_c m_2$ and $Q_3 \perp_c m_3$.

\medbreak

\ind (i)

\ind By part~(ii) $Q_2 \perp_c m_2$.

\ind By theorem~4.78(vi,ii) $m_1 \liesin Q_2$ and $c \in m_1$.

\ind Hence by theorem~4.49(iv) $m_1 \perp_c m_2$.

\ind Similarly $m_2 \perp_c m_3$ and $m_3 \perp_c m_1$.

\medbreak

\ind (iii)

\ind By theorem~4.78(vi) $m_3 \liesin Q_1$,

\ind and by part~(ii) $Q_3 \perp m_3$,

\ind so $Q_1 \perp Q_3$.

\ind Similarly $Q_2 \perp Q_1$ and $Q_3 \perp Q_2$.

\ind Theorem~4.78(vi) says that $Q_1 \meets_{m_2} Q_3$ and $Q_2 \meets_{m_3}
Q_1$ and $Q_3 \meets_{m_1} Q_2$.

\ind Thus $Q_1 \perp_{m_2} Q_3$ and $Q_2 \perp_{m_3} Q_1$ and $Q_3 \perp_{m_1}
Q_2$.

This proves the theorem. \qed }

\theorem 5.25. For any orthogonal coordinate frame $(a,b_1,b_2,b_3)$,
with coordinate axes $l_1,l_2,l_3$,

\item{} $\forall c\ (\pi_{l_1}(c) = \pi_1(c) \and \pi_{l_2}(c) = \pi_2(c) \and
\pi_{l_3}(c) = \pi_3(c))$

\smallskip\f
where $\pi_{l_1}(c),\pi_{l_2}(c),\pi_{l_3}(c)$ are orthogonal projections
defined before theorem~4.70 and $\pi_1(c),\pi_2(c),\pi_3(c)$ are the projections
defined relative to the coordinate frame in \S3.8.

\indentedlayout{

\proof

Consider any orthogonal coordinate frame $(a,b_1,b_2,b_3)$, with coordinate axes
$l_1,l_2,l_3$ and coordinate planes $P_1,P_2,P_3$, and any point $c$.

\ind By theorem~3.60 choose the planes $Q_1,Q_2,Q_3$ such that $c \in
Q_1,Q_2,Q_3$ and $P_1 \preparallel Q_1$ and $P_2 \preparallel Q_2$ and $P_3
\preparallel Q_3$ and $Q_1 \meets l_1$ and $Q_2 \meets l_2$ and $Q_3 \meets
l_3$.

\ind Choose the points $c_1,c_2,c_3$ such that $Q_1 \meets_{c_1} l_1$ and $Q_2
\meets_{c_2} l_2$ and $Q_3 \meets_{c_3} l_3$. (Thus $c_1 \equiv \pi_1(c)$ and
$c_2 \equiv \pi_2(c)$ and $c_3 \equiv \pi_3(c)$.)

\ind By theorem~4.78(i) $Q_1 \perp l_1$,

\ind so in fact $Q_1 \perp_{c_1} l_1$.

\ind Thus $\pi_{l_1}(c) = c_1 \equiv \pi_1(c)$.

\ind Similarly $\pi_{l_2}(c) = c_2 \equiv \pi_2(c)$ and $\pi_{l_3}(c) = c_3
\equiv \pi_3(c)$.

This shows that $\forall c\ (\pi_{l_1}(c) = \pi_1(c) \and \pi_{l_2}(c) =
\pi_2(c) \and \pi_{l_3}(c) = \pi_3(c))$. \qed }

\theorem 5.26. For any orthogonal coordinate frame $(a,b_1,b_2,b_3)$, with
coordinate axes $l_1,l_2,l_3$,

\item{} $\forall c_1\from l_1\ \forall c_2\from l_2\
\forall c_3\from l_3\ \exists c\ (\pi_{l_1}(c)=c_1 \and \pi_{l_2}(c)=c_2 \and
\pi_{l_3}(c)=c_3)$.

\indentedlayout{

\proof

Consider any points $c_1\from l_1$, $c_2\from l_2$ and $c_3\from l_3$.

\ind By theorem~4.50(ii) choose the planes $Q_1,Q_2,Q_3$ such that $Q_1
\perp_{c_1} l_1$ and $Q_2 \perp_{c_2} l_2$ and $Q_3 \perp_{c_3} l_3$.

\ind Since $Q_1 \perp l_1 \perp l_2 \perp Q_2$ theorem~5.6(iii) gives $Q_1
\perp Q_2$,

\ind and similarly $Q_3 \perp Q_1,Q_2$.

\ind By theorem~4.57(ii) choose the line $m_3$ such that $Q_1 \perp_{m_3} Q_2$.

\ind This entails $Q_1 \meets_{m_3} Q_2$, and so $Q_1 \apart Q_2$,

\ind and since $Q_3 \perp Q_1,Q_2$ theorem~4.57(v) gives $Q_3 \perp m_3$,

\ind so choose the point $c$ such that $Q_3 \perp_c m_3$.

\ind Then $c \in m_3 \liesin Q_1,Q_2$ and $c \in Q_3$,

\ind so $\pi_{l_1}(c)=c_1$ and $\pi_{l_2}(c)=c_2$ and $\pi_{l_3}(c)=c_3$.

\ind Thus $\exists c\ (\pi_{l_1}(c)=c_1 \and \pi_{l_2}(c)=c_2 \and
\pi_{l_3}(c)=c_3)$.

This shows that $\forall c_1\from l_1\ \forall c_2\from l_2\ \forall c_3\from
l_3\ \exists c\ (\pi_{l_1}(c)=c_1 \and \pi_{l_2}(c)=c_2 \and \pi_{l_3}(c)=c_3)$.
\qed }

\subhead{5.5. Relation between vectors and congruence}
This section brings together the concept of vector defined in \S3.4 and the
concept of congruence in chapter~4.

\defn Define the \i{length} of a vector $\v \equiv \vec ab$ as $\mod\v \equiv
\seg ab$.

\theorem 5.27.

\item{(i)} $\forall\u,\v\ (\u =_1 \v \imp \mod\u \cong \mod\v)$

\item{(ii)} $\forall\u,\v\ (\u =_2 \v \imp \mod\u \cong \mod\v)$

\item{(iii)} $\forall\u,\v\ (\u = \v \imp \mod\u \cong \mod\v)$

\item{(iv)} $\forall\u,\v\ (\mod\u \incong \mod\v \imp \u \apart \v)$

\indentedlayout{

\proof

(i)

Consider any vectors $\u \equiv \vec ab$ and $\v \equiv \vec cd$ such that $\u
=_1 \v$.

\ind This means $a,d \apart b,c$ and $ab \parallel cd$ and $ac \parallel bd$.

\ind Choose a plane $P$ such that $ab, cd \liesin P$, i.e., $a,b,c,d \in P$.

\ind Since $ab \parallel cd$ we have $b \apart c$, so define the line $n
\equiv bc \liesin P$.

\ind By theorem~2.37(ii) $a \sim_{cd,P} b$ and $b \sim_{ca,P} d$,

\ind so by theorem~2.24(ii) $a \simapart_{nP} d$,

\ind so by theorem~5.4(i) $\angle bca \cong \angle cbd$ and $\angle bcd \cong
\angle cba$.

\ind We also have $c \out ab$ and $b \out cd$, so $a,b,c$ and $d,c,b$ are
contralinear.

\ind Then by theorem~4.34(iv) (angle-side-angle) $\triangle abc \cong
\triangle dcb$,

\ind so $\mod\u \equiv \seg ab \cong \seg cd \equiv \mod\v$.

This shows that $\forall\u,\v\ (\u =_1 \v \imp \mod\u \cong \mod\v)$.

\medbreak

(ii)

Consider any vectors $\u,\v$ such that $\u =_2 \v$.

\ind Choose points $e,f$ such that $\u =_1 \vec ef$ and $\vec ef =_1 \v$.

\ind Then by part~(i) $\mod\u \cong \seg ef \cong \mod\v$.

This shows that $\forall\u,\v\ (\u =_2 \v \imp \mod\u \cong \mod\v)$.

\medbreak

(iii)

Consider any vectors $\u \equiv \vec ab$ and $\v \equiv \vec cd$ such that $\u =
\v$.

\ind Choose points $e,f$ such that $\vec ae =_2 \vec cf$ and $\vec eb =_2 \vec
fd$.

\ind Suppose $a=b$.

\iind Then by theorem~3.25(iii) $c=d$,

\iind so by theorem~4.4(iii) $\seg ab \cong \seg cd$.

\ind This shows that $a=b \imp \seg ab \cong \seg cd$.

\ind Suppose $a \apart b$.

\iind Then by theorem~3.25(x) $\vec ab =_2 \vec cd$,

\iind so by part~(ii) $\seg ab \cong \seg cd$.

\ind This shows that $a \apart b \imp \seg ab \cong \seg cd$.

\ind Hence by theorem~0.1 $\seg ab \cong \seg cd$, i.e., $\mod\u \cong
\mod\v$.

This shows that $\forall\u,\v\ (\u = \v \imp \mod\u \cong \mod\v)$.

\medbreak

(iv)

Consider any vectors $\u \equiv \vec ab$ and $\v \equiv \vec cd$ such that
$\mod\u \apart \mod\v$.

\ind By theorem~3.25(i) choose the point $e$ such that $\vec ab = \vec ce$.

\ind By part~(iii) $\seg ce \cong \seg ab \incong \seg cd$,

\ind so by theorem~4.2(ii) $e \apart d$.

\ind Hence $\vec ab \apart \vec cd$, i.e., $\u \apart \v$.

This shows that $\forall\u,\v\ (\mod\u \incong \mod\v \imp \u \apart \v)$. \qed
}

\theorem 5.28.

\item{(i)} $\forall\v\ \mod{-\v} = \mod\v$

\item{(ii)} $\forall\u,\v\ (\u \isosense \v \imp \mod{\u+\v} \cong \mod\u +
\mod\v)$

\item{(iii)} $\forall\v\ \forall n:\Z^+\ \mod{n\v} \cong n\cdot\mod\v$

\indentedlayout{

\proof

(i)

Consider any vector $\v \equiv \vec ab$.

\ind Then by theorem~2.38(iv) $\mod{-\v} \equiv \seg ba = \seg ab \equiv
\mod\v$.

This shows that $\forall\v\ \mod{-\v} = \mod\v$.

\medbreak

(ii)

Consider any vectors $\u \equiv \vec ab$ and $\v$ such that $\u \isosense \v$.

\ind By theorem~3.25(i) choose the point $c$ such that $\v = \vec bc$.

\ind Then by theorem~3.31(iv) $\B(a,b,c)$ and $\u,\v \isosense \vec ac =
\u+\v$,

\ind so by theorem~5.27(iii) and theorem~4.93(i) $\mod{\u+\v} \cong \mod{\vec
ac} \equiv \seg ac \equiv \seg ab + \seg bc \equiv \mod{\vec ab} + \mod{\vec bc}
\cong \mod\u + \mod\v$.

This shows that $\forall\u,\v\ (\u \isosense \v \imp \mod{\u+\v} \cong \mod\u +
\mod\v)$.

\medbreak

(iii)

Consider any vector $\v$.

\ind By theorem~3.31(viii) $\forall n:\Z^+\ n\v \isosense \v$.

\ind So by induction using part~(ii) $\forall n:\Z^+\ \mod{n\v} \cong
n\cdot\mod\v$.

This shows that $\forall\v\ \forall n:\Z^+\ \mod{n\v} \cong n\cdot\mod\v$. \qed
}

\theorem 5.29.

\item{(i)} $\forall\u,\v\ (\u \isosense \v \imp (\u \apart \v \iff \mod\u
\incong \mod\v))$

\item{(ii)} $\forall\u,\v\ (\u\apart\0 \and \u = \v \iff \u
\isosense \v \and \mod\u \cong \mod\v)$

\item{(iii)} $\forall\u\!\apart\!\0\ \forall^\# a,b\ \exists!\v\ (\v \isosense
\u \and \mod\v \cong \seg ab)$

\item{(iv)} $\forall a,b,c,a',b',c'\ (\vec ab = \vec{a'}{b'} \and \vec ac =
\vec{a'}{c'} \imp \triangle abc \cong \triangle{a'}{b'}{c'})$

\item{(v)} for any line $l$ and any autometry $f$ on $l$, $\forall a,b\from
l\ \vec ab = \vec{f(a)}{f(b)}$

\indentedlayout{

\proof

(i)

Consider any vectors $\u,\v$ such that $\u \isosense \v$.

\ind Choose points $a,b,c$ such that $\u = \vec ab$ and $\v = \vec ac$ and $b
\sim_a c$.

\ind Then by theorem~3.26(iii), theorem~4.3(iii) and theorem~5.27(iii) $\u
\apart \v \iff \vec ab \apart \vec ac \iff b \apart c \iff \seg ab \incong \seg
ac \iff \mod\u \incong \mod\v$.

This shows that $\forall\u,\v\ (\u \isosense \v \imp (\u \apart \v \iff \mod\u
\incong \mod\v))$.

\medbreak

(ii)

Consider any vectors $\u,\v$.

\ind Suppose $\u \apart \0$ and $\u = \v$.

\iind Then $\v = \u \apart \0$,

\iind so by theorem~3.31(iii) $\u \isosense \v$.

\iind By theorem~5.27(iii) $\mod\u \cong \mod\v$.

\ind This shows that $\u \apart \0 \and \u = \v \imp \u \isosense \v \and
\mod\u \cong \mod\v$.

\ind Conversely suppose $\u \isosense \v$ and $\mod\u \cong \mod\v$.

\iind By theorem~3.31(ii) $\u \apart \0$.

\iind By part~(i) $\u = \v$.

\ind This shows that $\u \isosense \v \and \mod\u \cong \mod\v \imp \u
\apart \0 \and \u = \v$.

This shows that $\forall\u,\v\ (\u\apart\0 \and \u = \v \iff \u \isosense \v
\and \mod\u \cong \mod\v)$.

\medbreak

(iii)

Consider any positive vector $\u \equiv \vec cd$ and any separate points $a,b$.

\ind Then $c \apart d$,

\ind so by theorem~4.3(iv) choose the point $e$ such that $e \sim_c d$ and
$\seg ce \cong \seg ab$.

\ind Then $\vec ce \isosense \vec cd \equiv \u$ and $\mod{\vec ce} \equiv
\seg ce \cong \seg ab$.

\ind Thus $\exists\v\ (\v \isosense \u \and \mod\v \cong \seg ab)$.

\ind For uniqueness consider any vectors $\v,\v'$ such that $\v,\v' \isosense
\u$ and $\mod\v,\mod{\v'} \cong \seg ab$.

\iind Then $\v \isosense \v'$ and $\mod\v \cong \mod{\v'}$,

\iind so by part~(ii) $\v = \v'$.

\ind This shows that $\exists^{\le1}\v\ (\v \isosense \u \and \mod\v \cong
\seg ab)$.

\ind Thus $\exists!\v\ (\v \isosense \u \and \mod\v \cong \seg ab)$.

This shows that $\forall\u\!\apart\!\0\ \forall^\# a,b\ \exists!\v\ (\v
\isosense \u \and \mod\v \cong \seg ab)$.

\medbreak

(iv)

Consider any points $a,b,c,a',b',c'$ such that $\vec ab = \vec{a'}{b'}$ and
$\vec ac = \vec{a'}{c'}$.

\ind Then $\vec bc = \vec ac - \vec ab = \vec{a'}{c'} - \vec{a'}{b'}
= \vec{b'}{c'}$.

\ind By theorem~5.27(iii) $\seg ab \cong \seg{a'}{b'}$ and $\seg ac \cong
\seg{a'}{c'}$ and $\seg bc \cong \seg{b'}{c'}$.

\ind Thus $\triangle abc \cong \triangle{a'}{b'}{c'}$.

This shows that $\forall a,b,c,a',b',c'\ (\vec ab = \vec{a'}{b'} \and \vec ac =
\vec{a'}{c'} \imp \triangle abc \cong \triangle{a'}{b'}{c'})$.

\medbreak

(v)

Consider any line $l$ and any autometry $f$ on $l$.

\ind Consider any points $a,b \in l$.

\iind Choose a point $c \in l$ such that $a,b \apart c$.

\iind By the definition of an autometry, $\seg ac \cong \seg{f(a)}{f(c)}$ and
$\seg bc \cong \seg{f(b)}{f(c)}$,

\iind and $\T(a,c,f(a),f(c))$ and $\T(b,c,f(b),f(c))$,

\iind so by theorem~3.31(xi) $\vec ac \isosense \vec{f(a)}{f(c)}$ and $\vec bc
\isosense \vec{f(b)}{f(c)}$,

\iind so by part~(ii) $\vec ac = \vec{f(a)}{f(c)}$ and $\vec bc =
\vec{f(b)}{f(c)}$,

\iind so $\vec ab = \vec ac - \vec bc = \vec{f(a)}{f(c)} -
\vec{f(b)}{f(c)} = \vec{f(a)}{f(b)}$.

\ind This shows that $\forall a,b\from l\ \vec ab = \vec{f(a)}{f(b)}$.

This proves part~(v). \qed }

\theorem 5.30.

\item{(i)} $\forall l\ \forall a,b,c,d\ (\vec ab = \vec cd \imp
\vec{\pi_l(a)}{\pi_l(b)} = \vec{\pi_l(c)}{\pi_l(d)})$

\item{(ii)} $\forall l\ \forall a,b,c,d\ (\vec{\pi_l(a)}{\pi_l(b)} \apart
\vec{\pi_l(c)}{\pi_l(d)} \imp \vec ab \apart \vec cd)$

\item{(iii)} $\forall l\ \forall a,b,c,d,e,f\ (\vec ab + \vec cd = \vec ef \imp
\vec{\pi_l(a)}{\pi_l(b)} + \vec{\pi_l(c)}{\pi_l(d)} =
\vec{\pi_l(e)}{\pi_l(f)})$

\indentedlayout{

\proof

Consider any line $l$ and any points $a,b,c,d$ such that $\vec ab = \vec cd$.

\ind Define the points $a_1 \equiv \pi_l(a)$ and $b_1 \equiv \pi_l(b)$ and $c_1
\equiv \pi_l(c)$ and $d_1 \equiv \pi_l(d)$.

\ind Choose the planes $P,Q,R,S$ such that $a \in P$ and $b \in Q$ and $c \in
R$ and $d \in S$ and $P \perp_{a_1} l$ and $Q \perp_{b_1} l$ and $R \perp_{c_1}
l$ and $S \perp_{d_1} l$.

\ind Then by theorem~5.8(i) $P \preparallel Q,R,S$.

\ind By theorem~3.25(i) choose the point $e$ such that $\vec{a_1}e =
\vec{a_1}{b_1} + \vec{d_1}{c_1}$.

\ind By theorem~3.27(ix) $e \in l$.

\ind By theorem~3.25(i) choose the points $b',c',d'$ such that
$\vec b{b_1} = \vec{a_1}{b'}$ and $\vec c{c_1} = \vec{a_1}{c'}$ and $\vec{d_1}d
= \vec{a_1}{d'}$.

\ind Since $b_1,b \in Q$ and $a_1 \in P$ and $P \preparallel Q$,
theorem~3.25(xvi) gives $b' \in P$,

\ind and similarly $c',d' \in P$.

\ind Now $\vec{a_1}e = \vec{a_1}{b_1} + \vec{d_1}{c_1} = \vec{a_1}a + \vec ab +
\vec b{b_1} + \vec{d_1}d - \vec cd + \vec c{c_1} = \vec{a_1}a + \vec{a_1}{b'} +
\vec{a_1}{d'} + \vec{a_1}{c'}$,

\ind so by theorem~3.27(x) $e \in P$.

\ind But by theorem~4.49(ii) $P \meets_{a_1} l$, so $e = a_1$,

\ind so $\vec{a_1}{b_1} + \vec{d_1}{c_1} = \vec{a_1}{a_1} = \0$,

\ind so $\vec{a_1}{b_1} = \vec{c_1}{d_1}$.

This shows that $\forall l\ \forall a,b,c,d\ (\vec ab = \vec cd \imp
\vec{\pi_l(a)}{\pi_l(b)} = \vec{\pi_l(c)}{\pi_l(d)})$.

\medbreak

(ii)

Consider any line $l$ and any points $a,b,c,d$ such that
$\vec{\pi_l(a)}{\pi_l(b)} \apart \vec{\pi_l(c)}{\pi_l(d)}$.

\ind Define the points $a_1 \equiv \pi_l(a)$ and $b_1 \equiv \pi_l(b)$ and $c_1
\equiv \pi_l(c)$ and $d_1 \equiv \pi_l(d)$.

\ind By theorem~3.25(i) choose the point $e$ such that $\vec ab = \vec ce$,

\ind and define the point $e_1 \equiv \pi_l(e)$.

\ind Then by part~(i) $\vec{c_1}{e_1} = \vec{a_1}{b_1} \apart \vec{c_1}{d_1}$,

\ind so by theorem~3.26(iii) $e_1 \apart d_1$,

\ind so by theorem~4.71(i) $e \apart d$,

\ind so $\vec ab \apart \vec cd$.

This shows that $\forall l\ \forall a,b,c,d\ (\vec{\pi_l(a)}{\pi_l(b)} \apart
\vec{\pi_l(c)}{\pi_l(d)} \imp \vec ab \apart \vec cd)$.

\medbreak

(iii)

Consider any line $l$ and any points $a,b,c,d,e,f$ such that $\vec ab + \vec cd
= \vec ef$.

\ind By theorem~3.25(i) choose the point $g$ such that $\vec cd = \vec bg$.

\ind Then $\vec ag \equiv \vec ab + \vec bg = \vec ab + \vec cd = \vec ef$,

\ind and by part~(i) $\vec{\pi_l(c)}{\pi_l(d)} = \vec{\pi_l(b)}{\pi_l(g)}$ and
$\vec{\pi_l(a)}{\pi_l(g)} = \vec{\pi_l(e)}{\pi_l(f)}$,

\ind so $\vec{\pi_l(a)}{\pi_l(b)} + \vec{\pi_l(c)}{\pi_l(d)} =
\vec{\pi_l(a)}{\pi_l(b)} + \vec{\pi_l(b)}{\pi_l(g)} \equiv
\vec{\pi_l(a)}{\pi_l(g)} = \vec{\pi_l(e)}{\pi_l(f)}$.

This shows that $\forall l\ \forall a,b,c,d,e,f\ (\vec ab + \vec cd = \vec ef
\imp \vec{\pi_l(a)}{\pi_l(b)} + \vec{\pi_l(c)}{\pi_l(d)} =
\vec{\pi_l(e)}{\pi_l(f)})$. \qed }

\theorem 5.31.

\item{(i)} $\forall a,b,c\ (\vec ab = \vec bc \iff 2\vec ab = \vec ac \iff
(b \text{ is a midpoint of $a$ and $c$}))$

\item{(ii)} $\forall a,c\ \exists!b\ b \text{ is a midpoint of $a$ and $c$}$

\indentedlayout{

\proof

(i)

Consider any points $a,b,c$.

\ind Then
$$\eqqalign\quad{
\vec ab = \vec bc
&\iff \vec ab+\vec ab = \vec ab + \vec bc &\text{by theorem~3.27(iii,vi)}\cr
&\iff 2\vec ab = \vec ac &\text{by theorem~3.27(i).}\cr
}$$

\ind Suppose $\vec ab = \vec bc$.

\iind Then by theorem~5.27(iii) $\seg ab \cong \seg bc$.

\iind Suppose $a \apart c$.

\iiind Then $a \apart b \OR b \apart c$.

\iiind But, since $\seg ab \cong \seg bc$, theorem~4.4(v) (positive
line segments) gives $a \apart b \iff b \apart c$.

\iiind So $a \apart b$ and $b \apart c$,

\iiind so by theorem~3.25(xiii) $c \in ab$,

\iiind so $b \in ac$,

\iiind so by theorem~4.38(i) $b \in \seg ac$.

\iind This shows that $a \apart c \imp b \in \seg ac$.

\iind Suppose $a = c$.

\iiind Then by theorem~3.26(vi) $\vec ab = \vec bc = \vec ba$,

\iiind so by theorem~3.26(iv) $a = b$,

\iiind so by theorem~2.40(viii) $b \in \seg ac$.

\iind This shows that $a = c \imp b \in \seg ac$.

\iind Thus by theorem~0.1 $b \in \seg ac$.

\iind Hence $b$ is a midpoint of $a$ and $c$.

\ind This shows that $\vec ab = \vec bc \imp (b \text{ is a midpoint of $a$ and
$c$})$.

\ind Conversely suppose $b$ is a midpoint of $a$ and $c$.

\iind Thus $b \in \seg ac$ and $\seg ab \cong \seg bc$.

\iind Suppose $a \apart c$.

\iiind By theorem~4.38(i) $\B(a,b,c)$,

\iiind so by theorem~3.31(iv) $\vec ab \isosense \vec bc$,

\iiind so by theorem~5.29(ii) $\vec ab = \vec bc$.

\iind This shows that $a \apart c \imp \vec ab = \vec bc$.

\iind Suppose $a = c$.

\iiind Then $b \in \seg aa$.

\iiind Theorem~2.40(xi) gives $b \in \seg aa \and b \apart a \iff \B(a,b,a)$,

\iiind so $b = a = c$,

\iiind so by theorem~3.26(vi) $\vec ab = \vec bc$.

\iind This shows that $a = c \imp \vec ab = \vec bc$.

\iind Thus by theorem~0.1 $\vec ab = \vec bc$.

\ind This shows that $(b \text{ is a midpoint of $a$ and $c$}) \imp
\vec ab = \vec bc$.

\ind Hence $\vec ab = \vec bc \iff 2\vec ab = \vec ac
\iff (b \text{ is a midpoint of $a$ and $c$})$.

This shows that $\forall a,b,c\ (\vec ab = \vec bc \iff 2\vec ab = \vec ac \iff
(b \text{ is a midpoint of $a$ and $c$}))$.

\medbreak

(ii)

Consider any points $a,c$.

\ind By theorem~3.30(i) $\exists!\u\ 2\u = \vec ac$,

\ind so by theorem~3.25(i) $\exists!b\ 2\vec ab = \vec ac$,

\ind so by part~(i) $\exists!b\ b \text{ is a midpoint of $a$ and $c$}$.

This shows that $\forall a,c\ \exists!b\ b \text{ is a midpoint of $a$ and
$c$}$. \qed }

\theorem 5.32.

\item{(i)} $\forall\u,\v,\x,\y\ (\u \isosense \v \and \x \isosense \y \and
\u \propapart \x \and \mod\u \cong \mod\x \and \mod\v \cong \mod\y \imp
\propA\u\v\x\y)$

\item{(ii)} $\forall\u,\v,\x,\y\ (\u \isosense \v \and \x \isosense \y \and
\mod\u \cong \mod\x \and \mod\v \cong \mod\y \imp \propB\u\v\x\y)$

\item{(iii)} $\forall\u,\v,\x,\y\ (\mod\u \cong \mod\x \and \propB\u\v\x\y
\imp \mod\v \cong \mod\y)$

\item{(iv)} $\forall\u,\u',\v,\v',\x,\x',\y,\y'\ (\propB\u\v\x\y \and \mod\u
\cong \mod{\u'} \and \mod\v \cong \mod{\v'} \and \mod\x \cong \mod{\x'} \and
\mod\y \cong \mod{\y'} \and \u' \isosense \v' \and \x' \isosense \y' \imp
\propB{\u'}{\v'}{\x'}{\y'})$

\item{(v)} $\forall\u,\v,\w\ (\v,\w \isosense \u \imp (\mod\v \shorter
\mod\w \iff (\v,\u) < (\w,\u)))$

\item{(vi)} $\forall\u,\v,\x,\y\ (\propB\u\v\x\y \imp (\mod\u \shorter \mod\v
\iff \mod\x \shorter \mod\y))$

\medskip\f
where in part~(v) $(\v,\u)$ and $(\w,\u)$ are vector ratios (see \S3.5).

\indentedlayout{

\proof

(i)

Consider any vectors $\u,\v,\x,\y$ such that $\u \isosense \v$ and $\x \isosense
\y$ and $\u \propapart \x$ and $\mod\u \cong \mod\x$ and $\mod\v \cong \mod\y$.

\ind Choose a point $o$.

\ind By theorem~3.25(i) choose the points $a,b,c,d$ such that $\u = \vec oa$
and $\v = \vec ob$ and $\x = \vec oc$ and $\y = \vec od$.

\ind Then $a \sim_o b$ and $c \sim_o d$ and $o,a,c$ are contralinear,

\ind so $o \apart a,b,c,d$ and $oa \meets_o oc$,

\ind so $a,b \out oc = od$ and $c,d \out oa = ob$, so $a,b \apart c,d$.

\ind Choose the plane $P \equiv oac$.

\ind Then $o,a,b \in oa \liesin P$ and $c,d \in oc \liesin P$.

\ind By theorem~4.38(ii) choose the midpoint $f$ of $b$ and $d$.

\ind Then $\seg bf \cong \seg df$, and by theorem~4.38(i) $\B(b,f,d)$, so $f
\in bd \liesin P$.

\ind Since $d \out oa = ob$ we have $o \out bd$, so $o \apart f$.

\ind Since $\seg ob \equiv \mod\v \cong \mod\y \equiv \seg od$ we have
$\triangle obf \cong \triangle odf$,

\ind so by theorem~4.24(ii) (side-side-side) $\angle ofb \cong \angle ofd$ and
$\angle bof \cong \angle dof$,

\ind so $\angle ofb$ is right, i.e., $bd \perp_f of$.

\ind Since $o \out bd = bf = df$ we have $b,d \out of$,

\ind so by theorem~2.23(vii) $a \sim_{of,P} b \simapart_{of,P} d \sim_{of,P} c$,

\ind so choose a point $e \from of$ such that $\B(a,e,c)$.

\ind Now $c \out oa$, so $o \out ac = ae = ce$, so $e \apart o$ and $a,c \out
oe=of$.

\ind By axiom~3.1 choose a line $m$ such that $o \in m$ and $m \parallel bd$.

\ind Then $b,d \out m$,

\ind and, by theorem~2.23(vii) and theorem~2.37(ii), $a \sim_{mP} b \sim_{mP}
d \sim_{mP} c$,

\ind so by theorem~2.17(vi) $e \sim_{mP} a,c \sim_{mP} b,d \sim_{mP} f$,

\ind so $f \out m$, so $of \apart m$,

\ind and by theorem~2.23(vi) $e \sim_o f$,

\ind so by theorem~2.62(iv) $\angle aoe = \angle bof \cong \angle dof =
\angle coe$,

\ind so since $\seg oa \equiv \mod\u \cong \mod\x \equiv \seg oc$
theorem~4.25(ii) (side-angle-side) gives $\triangle aoe \cong \triangle coe$,

\ind so by theorem~4.24(ii) (side-side-side) $\angle oea \cong \angle oec$,

\ind i.e., $\angle oea$ is right, i.e., $ac \perp_e oe$.

\ind Thus $ac \perp_e oe = of \perp_f bd$,

\ind so by theorem~5.9(ii) $ac \preparallel bd$,

\ind so $\x - \u = \vec oc - \vec oa = \vec ac \propto \vec bd = \vec od - \vec
ob = \y - \v$.

\ind By theorem~3.32(viii) $\u \propto \v$ and $\x \propto \y$,

\ind so the conditions are satisfied for $\propA\u\v\x\y$.

This shows that $\forall\u,\v,\x,\y\ (\u \isosense \v \and \x \isosense \y \and
\u \propapart \x \and \mod\u \cong \mod\x \and \mod\v \cong \mod\y \imp
\propA\u\v\x\y)$.

\medbreak

(ii)

Consider any vectors $\u,\v,\x,\y$ such that $\u \isosense \v$ and $\x \isosense
\y$ and $\mod\u \cong \mod\x$ and $\mod\v \cong \mod\y$.

\ind Choose a point $o$.

\ind By theorem~3.25(i) choose the points $a,b,c,d$ such that $\u = \vec oa$
and $\v = \vec ob$ and $\x = \vec oc$ and $\y = \vec od$.

\ind Then $a \sim_o b$ and $c \sim_o d$,

\ind so $o \apart a,b,c,d$ and $oa = ob$ and $oc = od$.

\ind By theorem~2.7(ii) choose a line $l$ such that $o \in l$ and $l \apart
oa,oc$.

\ind Choose a point $g \from l$ such that $g \apart o$,

\ind and by axiom~4.2 choose a point $e$ such that $\B(g,o,e)$ and $\seg oa
\cong \seg oe$,

\ind and choose a point $f$ such that $\B(g,o,f)$ and $\seg ob \cong \seg of$.

\ind Then $e \sim_o f$,

\ind and $a,c \out l = oe$, so $o,a,e$ and $o,c,e$ are contralinear.

\ind This gives $\vec oe \isosense \vec of$ and $\vec oa \propapart \vec oe$
and $\vec oe \propapart \vec oc$ and $\seg oe \cong \seg oa \cong \seg oc$ and
$\seg of \cong \seg ob \cong \seg od$,

\ind so by part~(i) $\propA{\vec oa}{\vec ob}{\vec oe}{\vec of}$ and
$\propA{\vec oe}{\vec of}{\vec oc}{\vec od}$,

\ind so $\propB{\vec oa}{\vec ob}{\vec oc}{\vec od}$,

\ind i.e., $\propB\u\v\x\y$.

This shows that $\forall\u,\v,\x,\y\ (\u \isosense \v \and \x \isosense \y \and
\mod\u \cong \mod\x \and \mod\v \cong \mod\y \imp \propB\u\v\x\y)$.

\medbreak

(iii)

Consider any vectors $\u,\v,\x,\y$ such that $\mod\u \cong \mod\x$ and
$\propB\u\v\x\y$.

\ind By theorem~3.35(ii) $\u \propto \v$ and $\v,\x \apart \0$,

\ind so by theorem~3.32(viii) $\u \isosense \v \OR -\u \isosense \v$.

\ind By theorem~5.29(iii) choose the vector $\y'$ such that $\x \isosense \y'$
and $\mod\v \cong \mod{\y'}$.

\ind Suppose $\u \isosense \v$.

\iind Then by part~(ii) $\propB\u\v\x{\y'}$,

\iind so by theorem~3.35(i) $\y' = \y$,

\iind so by theorem~5.27(iii) $\mod\v \cong \mod{\y'} \cong \mod\y$.

\ind This shows that $\u \isosense \v \imp \mod\v \cong \mod\y$.

\ind Suppose $-\u \isosense \v$.

\iind Then $\mod{-\u} = \mod\u \cong \mod\x$,

\iind so by part~(ii) $\propB{(-\u)}\v\x{\y'}$,

\iind so by theorem~3.35(xiii) $\propB\u{(-\v)}\x{\y'}$,

\iind so by theorem~3.36(v) $\propB\u\v\x{(-\y')}$,

\iind so by theorem~3.35(i) $-\y' = \y$,

\iind so by theorem~5.27(iii) $\mod\v \cong \mod{\y'} = \mod{-\y'} \cong
\mod\y$.

\ind This shows that $-\u \isosense \v \imp \mod\v \cong \mod\y$.

\ind This in either case $\mod\v \cong \mod\y$.

This shows that $\forall\u,\v,\x,\y\ (\mod\u \cong \mod\x \and \propB\u\v\x\y
\imp \mod\v \cong \mod\y)$.

\medbreak

(iv)

Consider any vectors $\u,\u',\v,\v',\x,\x',\y,\y'$ such that $\propB\u\v\x\y$
and $\mod\u \cong \mod{\u'}$ and $\mod\v \cong \mod{\v'}$ and $\mod\x \cong
\mod{\x'}$ and $\mod\y \cong \mod{\y'}$ and $\u' \isosense \v'$ and $\x'
\isosense \y'$.

\ind By theorem~3.35(ii) $\u \propto \v$,

\ind so by theorem~3.32(viii) $\u \isosense \v \OR -\u \isosense \v$.

\ind Suppose $\u \isosense \v$.

\iind Then by theorem~3.35(v) $\x \isosense \y$,

\iind so by part~(ii) $\propB{\u'}{\v'}\u\v$ and $\propB\x\y{\x'}{\y'}$,

\iind so by theorem~3.35(xi) $\propB{\u'}{\v'}{\x'}{\y'}$.

\ind This shows that $\u \isosense \v \imp \propB{\u'}{\v'}{\x'}{\y'}$.

\ind Suppose $-\u \isosense \v$.

\iind By theorem~3.36(v) $\propB{(-\u)}\v{(-\x)}\y$,

\iind so by theorem~3.35(v) $-\x \isosense \y$,

\iind and by theorem~5.28(i) $\mod{-\u} = \mod\u \cong \mod{\u'}$ and
$\mod{-\x} = \mod\x \cong \mod{\x'}$,

\iind so by part~(ii) $\propB{\u'}{\v'}{(-\u)}\v$ and
$\propB{(-\x)}\y{\x'}{\y'}$,

\iind so by theorem~3.35(xi) $\propB{\u'}{\v'}{\x'}{\y'}$.

\ind This shows that $-\u \isosense \v \imp \propB{\u'}{\v'}{\x'}{\y'}$.

\ind Thus in both cases $\propB{\u'}{\v'}{\x'}{\y'}$.

This shows that $\forall\u,\u',\v,\v',\x,\x',\y,\y'\ (\propB\u\v\x\y \and \mod\u
\cong \mod{\u'} \and \mod\v \cong \mod{\v'} \and \mod\x \cong \mod{\x'} \and
\mod\y \cong \mod{\y'} \and \u' \isosense \v' \and \x' \isosense \y' \imp
\propB{\u'}{\v'}{\x'}{\y'})$.

\medbreak

(v)

Consider any vectors $\u,\v,\w$ such that $\v,\w \isosense \u$.

\ind Suppose $\mod\v \shorter \mod\w$.

\iind By theorem~3.32(viii) $\v,\w \propto \u$,

\iind and by theorem~5.27(iv) $\v \apart \w$,

\iind so by theorem~3.32(xii,ix) $\w-\v \propto \u$,

\iind so by theorem~3.32(viii) $\w-\v \isosense \u \OR \v-\w \isosense \u$.

\iind If $\v-\w \isosense \u$ then $\v-\w \isosense \w$, so by
theorem~5.28(ii) $\mod\w + \mod{\v-\w} = \mod\v$, so by theorem~4.94(v) $\mod\w
\shorter \mod\v$, contrary to hypothesis.

\iind Thus in fact $\w-\v \isosense \u$,

\iind so by theorem~3.42(viii) $(\v,\u) < (\w,\u)$.

\ind This shows that $\mod\v \shorter \mod\w \imp (\v,\u) < (\w,\u)$.

\ind Conversely suppose $(\v,\u) < (\w,\u)$.

\iind By theorem~3.42(viii) $\w-\v \isosense \u \isosense \v$,

\iind so by theorem~5.28(ii) $\mod\v + \mod{\w-\v} = \mod\w$,

\iind so by theorem~4.94(v) $\mod\v \shorter \mod\w$.

\ind This shows that $(\v,\u) < (\w,\u) \imp \mod\v \shorter \mod\w$.

This shows that $\forall\u,\v,\w\ (\v,\w \isosense \u \imp (\mod\v \shorter
\mod\w \iff (\v,\u) < (\w,\u)))$.

\medbreak

(vi)

Consider any vectors $\u,\v,\x,\y$ such that $\u \isosense \v$ and
$\propB\u\v\x\y$.

\ind By theorem~3.35(v) $\x \isosense \y$,

\ind so $(\u,\v) = (\x,\y)$,

\ind and by theorem~3.35(ii,vi) $\v,\y \apart \0$, so $\propB\v\v\y\y$, so
$(\v,\v) = (\y,\y)$,

\ind so
$$\eqqalign\quad{
\mod\u \shorter \mod\v
&\iff (\u,\v) < (\v,\v) &\text{by part~(v)} \cr
&\iff (\x,\y) < (\y,\y) &\cr
&\iff \mod\x \shorter \mod\y &\text{by part~(v).} \cr
}$$

This shows that $\forall\u,\v,\x,\y\ (\u \isosense \v \and \propB\u\v\x\y \imp
(\mod\u \shorter \mod\v \iff \mod\x \shorter \mod\y))$.~(1)

Consider any vectors $\u,\v,\x,\y$ such that $-\u \isosense \v$ and
$\propB\u\v\x\y$.

\ind By theorem~3.36(v) $\propB{(-\u)}\v{(-\x)}\y$,

\ind so, by (1), $\mod{-\u} \shorter \mod\v \iff \mod{-\x} \shorter \mod\y$,

\ind i.e., $\mod\u \shorter \mod\v \iff \mod\x \shorter \mod\y$.

This shows that $\forall\u,\v,\x,\y\ (-\u \isosense \v \and \propB\u\v\x\y \imp
(\mod\u \shorter \mod\v \iff \mod\x \shorter \mod\y))$.~(2)

Consider any vectors $\u,\v,\x,\y$ such that $\propB\u\v\x\y$.

\ind By theorem~3.35(ii) $\u \propto \v$,

\ind so by theorem~3.32(viii) $\u \isosense \v \OR -\u \isosense \v$.

\ind By (1) and (2) each disjunct implies $\mod\u \shorter \mod\v \iff \mod\x
\shorter \mod\y$.

This shows that $\forall\u,\v,\x,\y\ (\propB\u\v\x\y \imp (\mod\u \shorter
\mod\v \iff \mod\x \shorter \mod\y))$. \qed }

\theorem 5.33.

\item{(i)} $\forall^\# a,b\ \forall^\# a',b'\ (\C ab \imp \forall c\from ab\
\forall c'\from a'b'\ (T_{ab}^{a'b'}(c,c') \iff f(c) = f'(c')))$

\item{(ii)} $\forall^\text{cl} c_1,c_2,c_3\ \forall^\text{cl} d_1,d_2,d_3\
(\triangle{c_1}{c_2}{c_3} \cong \triangle{d_1}{d_2}{d_3} \imp \forall
a,b,c,d,a',b',c',d'\ \newline (T_{c_1c_2c_3}^{d_1d_2d_3}(a,a') \and
T_{c_1c_2c_3}^{d_1d_2d_3}(b,b') \and T_{c_1c_2c_3}^{d_1d_2d_3}(c,c') \and
T_{c_1c_2c_3}^{d_1d_2d_3}(d,d') \and \vec ab = \vec cd \imp \vec{a'}{b'} =
\vec{c'}{d'}))$

\medskip\f
where $T_{ab}^{a'b'}$ and $T_{abc}^{a'b'c'}$ are the isometry relations defined
in \S4.7 and \S4.8; in part~(i) $f$ is the coordinate function on $ab$
determined by $a$ and $b$, and $f'$ is the coordinate function on $a'b'$
determined by $a'$ and $b'$.

\indentedlayout{

\proof

(i)

Consider any separate points $a,b$ and any separate points $a',b'$ such that $\C
ab$, defining coordinate functions $f$ on $ab$ and $f'$ on $a'b'$.

\ind Consider any points $c\from ab$ and $c'\from a'b'$ such that
$T_{ab}^{a'b'}(c,c')$.

\iind Thus $\C ac$ and $\C bc$.

\iind By theorem~3.31(x) choose a point $d \from ab$ such that $\vec ad, \vec
cd \isosense \vec ab$.

\iind By theorem~4.83(v) choose the point $d'$ such that $T_{ab}^{a'b'}(d,d')$.

\iind Thus $d' \in a'b'$ and $\C ad$ and $\C bd$.

\iind By theorem~4.83(vii) $\C cd$.

\iind By theorem~3.31(xi) and theorem~4.84(v) $\T(a,d,a,b)$, so
$\T(a',d',a',b')$, so $\vec{a'}{d'} \isosense \vec{a'}{b'}$,

\iind and similarly $\T(c,d,a,b)$, so
$\T(c',d',a',b')$, so $\vec{c'}{d'} \isosense \vec{a'}{b'}$.

\iind By theorem~5.32(ii) $\propB{\vec ad}{\vec
ab}{\vec{a'}{d'}}{\vec{a'}{b'}}$ and $\propB{\vec cd}{\vec
ab}{\vec{c'}{d'}}{\vec{a'}{b'}}$,

\iind so $(\vec ad, \vec ab) = (\vec{a'}{d'}, \vec{a'}{b'})$ and
$(\vec cd, \vec ab) = (\vec{c'}{d'}, \vec{a'}{b'})$,

\iind so $f(c) \equiv ((\vec ad, \vec ab), (\vec cd, \vec ab))
= ((\vec{a'}{d'}, \vec{a'}{b'}), (\vec{c'}{d'}, \vec{a'}{b'})) \equiv f'(c')$.

\ind This shows that $\forall c\from ab\ \forall c'\from a'b'\
(T_{ab}^{a'b'}(c,c') \imp f(c) = f'(c'))$.

\ind Conversely consider any points $c \from ab$ and $c' \from a'b'$ such that
$f(c) = f'(c')$.

\iind By theorem~4.83(v) choose the point $c''$ such that
$T_{ab}^{a'b'}(c,c'')$.

\iind Then $c'' \in a'b'$,

\iind so, as just shown, this implies $f(c) = f'(c'')$,

\iind so $f'(c') = f(c) = f'(c'')$,

\iind so $c' = c''$,

\iind so $T_{ab}^{a'b'}(c,c')$.

\ind This shows that $\forall c\from ab\ \forall c'\from a'b'\ (f(c) = f'(c')
\imp T_{ab}^{a'b'}(c,c'))$.

This shows that $\forall^\# a,b\ \forall^\# a',b'\ (\C ab \imp \forall c\from
ab\ \forall c'\from a'b'\ (T_{ab}^{a'b'}(c,c') \iff f(c) = f'(c')))$.

\medbreak

(ii)

Consider any contralinear points $c_1,c_2,c_3$ and any contralinear points
$d_1,d_2,d_3,$ such that $\triangle{c_1}{c_2}{c_3} \cong
\triangle{d_1}{d_2}{d_3}$.

\ind Define $T \equiv T_{c_1c_2c_3}^{d_1d_2d_3}$.

\ind Consider any points $a,b,c,d,a',b',c',d'$ such that $T(a) = a'$ and $T(b) =
b'$ and $T(c) = c'$ and $T(d) = d'$ and $\vec ab =_1 \vec cd$.

\iind Then $a,d \apart b,c$ and $ab \parallel cd$ and $ac \parallel bd$,

\iind so $a',d' \apart b',c'$,

\iind so $T(ab,a'b')$ and $T(cd,c'd')$,

\iind so by theorem~4.88(viii) $a'b' \parallel c'd'$ and $a'c' \parallel b'd'$,

\iind so $\vec{a'}{b'} =_1 \vec{c'}{d'}$.

\ind This shows that $\forall a,b,c,d,a',b',c',d'\ (T(a) = a' \and T(b) = b'
\and T(c) = c' \and T(d) = d' \and \vec ab =_1 \vec cd \imp \vec{a'}{b'} =_1
\vec{c'}{d'})$.~(1)

\ind Consider any points $a,b,c,d,a',b',c',d'$ such that $T(a) = a'$ and $T(b) =
b'$ and $T(c) = c'$ and $T(d) = d'$ and $\vec ab =_2 \vec cd$.

\iind Choose points $e,f$ such that $\vec ab =_1 \vec ef$ and $\vec ef =_1
\vec cd$.

\iind Choose the points $e',f'$ such that $T(e) = e'$ and $T(f) = f'$.

\iind Then by (1) $\vec{a'}{b'} =_1 \vec{e'}{f'}$ and $\vec{e'}{f'} =_1
\vec{c'}{d'}$,

\iind so $\vec{a'}{b'} =_2 \vec{c'}{d'}$.

\ind This shows that $\forall a,b,c,d,a',b',c',d'\ (T(a) = a' \and T(b) = b'
\and T(c) = c' \and T(d) = d' \and \vec ab =_2 \vec cd \imp \vec{a'}{b'} =_2
\vec{c'}{d'})$.~(2)

\ind Consider any points $a,b,c,d,a',b',c',d'$ such that $T(a) = a'$ and $T(b) =
b'$ and $T(c) = c'$ and $T(d) = d'$ and $\vec ab = \vec cd$.

\iind Choose points $e,f$ such that $\vec ae =_2 \vec cf$ and $\vec eb =_2
\vec fd$.

\iind Choose the points $e',f'$ such that $T(e) = e'$ and $T(f) = f'$.

\iind Then by (2) $\vec{a'}{e'} =_2 \vec{c'}{f'}$ and $\vec{e'}{b'} =_2
\vec{f'}{d'}$,

\iind so $\vec{a'}{b'} = \vec{c'}{d'}$.

\ind This shows that $\forall a,b,c,d,a',b',c',d'\ (T(a) = a' \and T(b) = b'
\and T(c) = c' \and T(d) = d' \and \vec ab = \vec cd \imp \vec{a'}{b'} =
\vec{c'}{d'})$.

This proves part~(ii). \qed }

\theorem 5.34. For any line $l$, and points $0,1\from l$ such that $0 \apart
1$, $$ \forall a,b,c,d\from l\ (\vec ab \apart \vec cd \iff b-a \apart d-c). $$
(Here we are using the subtraction function in the ordered abelian group $\Cal
P_{0,1}(l)$; see \S4.13.)

\indentedlayout{

\proof

Consider any points $a,b,c,d\from l$.

\ind Suppose $\vec ab \apart \vec cd$.

\iind Then $\vec ab \apart \0 \OR \0 \apart \vec cd$,

\iind so by theorem~3.26(ix) $a \apart b \OR c \apart d$.

\ind This shows that $\vec ab \apart \vec cd \imp a \apart b \OR c \apart d$.

\ind Suppose $b-a \apart d-c$.

\iind Then $b-a \apart 0 \OR 0 \apart d-c$,

\iind so $a \apart b \OR c \apart d$.

\ind This shows that $b-a \apart d-c \imp a \apart b \OR c \apart d$.

\ind Suppose $a \apart b$.

\iind By theorem~3.25(i) choose the point $e$ such that $\vec ab = \vec ce$.

\iind Then by theorem~3.25(xiii) $e \in l$,

\iind and by theorem~3.26(ix) $\vec ab \apart \0$,

\iind so by theorem~5.29(ii) $\vec ab \isosense \vec ce$ and $\seg ab \cong
\seg ce$,

\iind so by theorem~3.31(xi) $\T(a,b,c,e)$.

\iind Then by theorem~4.111(ii) $b-a = e-c$,

\iind so $\vec ab \apart \vec cd \iff e \apart d \iff e-c \apart d-c \iff b-a
\apart d-c$.

\ind This shows that $a \apart b \imp (\vec ab \apart \vec cd \iff b-a \apart
d-c)$.

\ind Similarly $c \apart d \imp (\vec ab \apart \vec cd \iff b-a \apart d-c)$.

\ind Hence $\vec ab \apart \vec cd \iff b-a \apart d-c$.

This shows that $\forall a,b,c,d\from l\ (\vec ab \apart \vec cd \iff b-a \apart
d-c)$. \qed }

\subhead{5.6. Similarity of triangles and proportion}

\defn For any separate points $a,b,c$ and separate points $d,e,f$, the triangles
$\triangle abc$ and $\triangle def$ are \i{similar}, $\triangle abc \similar
\triangle def$, iff $$ \angle abc \cong \angle def \and \angle cab \cong \angle
fde \and \angle bca \cong \angle efd. $$

\medskip\f
(By theorem 4.24(ii) (side-side-side) $\triangle abc \cong \triangle def \imp
\triangle abc \similar \triangle def$.)

\theorem 5.35.

\item{(i)} $\forall o,a,b,c,d\ (o,a,c \cl \and a \sim_o b \and c \sim_o
d \imp (\propB{\vec oa}{\vec ob}{\vec oc}{\vec od} \iff {\triangle oac \similar
\triangle obd}))$

\item{(ii)} $\forall o,a,b,c,d\ (o,a,c \cl \and \B(a,o,b) \and \B(c,o,d)
\imp (\propB{\vec oa}{\vec ob}{\vec oc}{\vec od} \iff
\triangle oac \similar \triangle obd))$

\item{(iii)} $\forall^\text{cl} a,b,c\ \forall^\# a',b',c'\ (\triangle abc
\similar \triangle{a'}{b'}{c'} \iff \exists a^*,b^*,c^*\ (\propB{\vec
ab}{\vec{a^*}{b^*}}{\vec ac}{\vec{a^*}{c^*}} \and \triangle{a^*}{b^*}{c^*} \cong
\triangle{a'}{b'}{c'}))$

\indentedlayout{

\proof

(i)

Consider any points $o,a,b,c,d$ such that $o,a,c$ are contralinear and $a \sim_o
b$ and $c \sim_o d$.

\ind Then $c \out oa = ob$, so $b \out oc=od$,

\ind so $\apart\!(o,a,c)$ and $\apart\!(o,b,d)$.

\ind By theorem~2.62(iv) $\angle aoc = \angle aod = \angle bod$.

\ind Also $\vec oa \propto \vec ob$ and $\vec oc \propto \vec od$ and
$\vec oa \propapart \vec oc$.

\ind Then
$$\eqqalign\quad{
\propB{\vec oa}{\vec ob}{\vec oc}{\vec od}
&\iff ac \preparallel bd &\text{by theorem~3.37(i)} \cr
&\iff \angle oac \cong \angle obd \and \angle oca \cong \angle odb
&\text{by theorem~5.4(iii)} \cr
&\iff \triangle oac \similar \triangle obd. &\cr
}$$

This shows that $\forall o,a,b,c,d\ (o,a,c \cl \and a \sim_o b \and c \sim_o d
\imp (\propB{\vec oa}{\vec ob}{\vec oc}{\vec od} \iff \triangle oac \similar
\triangle obd))$.

\medbreak

(ii)

Consider any points $o,a,b,c,d$ such that $o,a,c$ are contralinear and
$\B(a,o,b)$ and $\B(c,o,d)$.

\ind By theorem~4.32(i) (opposite angles) $\angle aoc \cong \angle bod$.

\ind Define the plane $P \equiv oac$. Then $b \in oa \liesin P$ and $d \in oc
\liesin P$.

\ind Now $o \in ab,cd$ and $c \out oa = ob = ab$, so $a,b \out oc = od = cd$, so
$d \out oa = ab$,

\ind so $a \simapart_{cd,P} b$ and $c \simapart_{ab,P} d$,

\ind and $b \out ac$, so $ac \apart bd$.

\ind By theorem~2.23(x) $o \sim_a b$ and $o \sim_b a$ and $o \sim_c d$ and $o
\sim_d c$.

\ind Then
$$\eqqalign\quad{
\propB{\vec oa}{\vec ob}{\vec oc}{\seg od}
&\iff ac \preparallel bd &\text{by theorem~3.37(ii)} \cr
&\iff ac \parallel bd &\text{by theorem~3.4(iv)} \cr
&\iff \angle bac \cong \angle abd \and \angle dca \cong \angle cdb &\text{by
theorem~5.4(i)} \cr
&\iff \angle oac \cong \angle obd \and \angle oca \cong \angle odb &\text{by
theorem~2.62(iv)} \cr
&\iff \triangle oac \similar \triangle obd. &\cr
}$$

This shows that $\forall o,a,b,c,d\ (o,a,c \cl \and \B(a,o,b) \and \B(c,o,d)
\imp (\propB{\vec oa}{\vec ob}{\vec oc}{\seg od} \iff \triangle oac \similar
\triangle obd))$.

\medbreak

(iii)

Consider any contralinear points $a,b,c$ and any separate points $a',b',c'$.

\ind Suppose $\triangle abc \similar \triangle{a'}{b'}{c'}$.

\iind By theorem~4.3(iv) choose the point $b^*$ such that $b^* \sim_a b$ and
$\seg a{b^*} \cong \seg{a'}{b'}$,

\iind and the point $c^*$ such that $c^* \sim_a c$ and $\seg a{c^*} \cong
\seg{a'}{c'}$.

\iind By theorem~2.62(iv) $\angle{b^*}a{c^*} = \angle bac \cong
\angle{b'}{a'}{c'}$,

\iind so by theorem~4.25(ii) (side-angle-side) $\triangle a{b^*}{c^*}
\cong \triangle{a'}{b'}{c'}$,

\iind so $\triangle abc \similar \triangle{a'}{b'}{c'} \similar
\triangle a{b^*}{c^*}$,

\iind so by part~(i) $\propB{\vec ab}{\vec a{b^*}}{\vec ac}{\vec a{c^*}}$.

\iind Thus $\exists a^*,b^*,c^*\ (\propB{\vec ab}{\vec{a^*}{b^*}}{\vec
ac}{\vec{a^*}{c^*}} \and \triangle{a^*}{b^*}{c^*} \cong \triangle{a'}{b'}{c'})$.

\ind This shows that $\triangle abc \similar \triangle{a'}{b'}{c'} \imp
\exists a^*,b^*,c^*\ (\propB{\vec ab}{\vec{a^*}{b^*}}{\vec
ac}{\vec{a^*}{c^*}} \and \triangle{a^*}{b^*}{c^*} \cong \triangle{a'}{b'}{c'})$.

\ind Conversely suppose $\exists a^*,b^*,c^*\ (\propB{\vec
ab}{\vec{a^*}{b^*}}{\vec ac}{\vec{a^*}{c^*}} \and \triangle{a^*}{b^*}{c^*} \cong
\triangle{a'}{b'}{c'})$.

\iind Choose such points $a^*,b^*,c^*$.

\iind By theorem~3.35(ii) $\vec{a^*}{b^*}, \vec{a^*}{c^*} \apart \0$,
so $a^* \apart b^*,c^*$.

\iind By theorem~3.25(i) choose points $b^\dagger,c^\dagger$ such that
$\vec{a^*}{b^*} = \vec a{b^\dagger}$ and $\vec{a^*}{c^*} = \vec a{c^\dagger}$.

\iind Then $\propB{\vec ab}{\vec a{b^\dagger}}{\vec ac}{\vec a{c^\dagger}}$,

\iind so by theorem~3.35(ii) $\vec a{b^\dagger},\vec a{c^\dagger} \apart \0$
and $\vec ab \propto \vec a{b^\dagger}$ and $\vec ac \propto \vec a{c^\dagger}$,

\iind so $a \apart b^\dagger,c^\dagger$ and $b^\dagger \in ab$ and $c^\dagger
\in ac$,

\iind so $b \sim_{a,ab} b^\dagger \OR b \simapart_{a,ab} b^\dagger$ and
$c \sim_{a,ac} c^\dagger \OR c \simapart_{a,ac} c^\dagger$,

\iind i.e., $b \sim_a b^\dagger \OR \B(b,a,b^\dagger)$ and
$c \sim_a c^\dagger \OR \B(c,a,c^\dagger)$.

\iind Suppose $b \sim_a b^\dagger$.

\iiind Then $\vec ab \isosense \vec a{b^\dagger}$,

\iiind so by theorem~3.35(v) $\vec ac \isosense \vec a{c^\dagger}$,

\iiind so $c \sim_a c^\dagger$.

\iiind Then by part~(i) $\triangle abc \similar \triangle
a{b^\dagger}{c^\dagger}$.

\iind This shows that $b \sim_a b^\dagger \imp \triangle abc \similar \triangle
a{b^\dagger}{c^\dagger}$.

\iind Similarly $c \sim_a c^\dagger \imp \triangle abc \similar \triangle
a{b^\dagger}{c^\dagger}$.

\iind If $\B(b,a,b^\dagger)$ and $\B(c,a,c^\dagger)$ then by part~(ii)
$\triangle abc \similar \triangle a{b^\dagger}{c^\dagger}$.

\iind Thus in all cases $\triangle abc \similar \triangle
a{b^\dagger}{c^\dagger}$.

\iind Also by theorem~5.29(iv) $\triangle a{b^\dagger}{c^\dagger} \cong
\triangle{a^*}{b^*}{c^*}$.

\iind So $\triangle abc \similar \triangle a{b^\dagger}{c^\dagger} \cong
\triangle{a^*}{b^*}{c^*} \cong \triangle{a'}{b'}{c'}$.

\ind This shows that $\exists a^*,b^*,c^*\ (\propB{\vec
ab}{\vec{a^*}{b^*}}{\vec ac}{\vec{a^*}{c^*}} \and \triangle{a^*}{b^*}{c^*} \cong
\triangle{a'}{b'}{c'}) \imp \triangle abc \similar \triangle{a'}{b'}{c'}$.

This shows that $\forall^\text{cl} a,b,c\ \forall^\# a',b',c'\ (\triangle abc
\similar \triangle{a'}{b'}{c'} \iff \newline \exists a^*,b^*,c^*\ (\propB{\vec
ab}{\vec{a^*}{b^*}}{\vec ac}{\vec{a^*}{c^*}} \and \triangle{a^*}{b^*}{c^*} \cong
\triangle{a'}{b'}{c'}))$. \qed }

\theorem 5.36.

\item{} $\forall l,m\ \forall c,d,e,f\from m\ (\pi_l(c) \apart \pi_l(d)
\and \pi_l(e) \apart \pi_l(f) \imp
\propB{\vec cd}{\vec ef}{\vec{\pi_l(c)}{\pi_l(d)}}
{\vec{\pi_l(e)}{\pi_l(f)}})$

\indentedlayout{

\proof

Consider any lines $l,m$ and any points $c,d,e,f\from m$ such that $\pi_l(c)
\apart \pi_l(d)$ and $\pi_l(e) \apart \pi_l(f)$.

\ind By theorem~4.64(i) choose the planes $Q,R,S,T$ such that $c \in Q$
and $d \in R$ and $e \in S$ and $f \in T$ and $Q,R,S,T \perp l$.

\ind Then $Q \perp_{\pi_l(c)} l$ and $R \perp_{\pi_l(d)} l$ and $S
\perp_{\pi_l(e)} l$ and $T \perp_{\pi_l(f)} l$,

\ind so by theorem~4.49(ii)
$Q \meets_{\pi_l(c)} l$ and $R \meets_{\pi_l(d)} l$ and $S \meets_{\pi_l(e)} l$
and $T \meets_{\pi_l(f)} l$.

\ind By theorem~3.9(i) $c \apart d$ and $e \apart f$ and $Q \meets m$,

\ind so $m \liesout Q$.

\ind Also $Q \preparallel R,S,T$.

\ind Then by theorem~3.37(vi)
$\propB{\vec cd}{\vec ef}{\vec{\pi_l(c)}{\pi_l(d)}}{\vec{\pi_l(e)}{\pi_l(f)}}$.

This shows that $\forall l,m\ \forall c,d,e,f\from m\ (\pi_l(c) \apart \pi_l(d)
\and \pi_l(e) \apart \pi_l(f) \imp \propB{\vec cd}{\vec
ef}{\vec{\pi_l(c)}{\pi_l(d)}} {\vec{\pi_l(e)}{\pi_l(f)}})$. \qed }

\subhead{5.7. Pascal's theorem}

\defn Given separate points $a,b$ and an angle $\angle cde$, use
theorem~4.3(iv) to choose the point $f$ such that $c \sim_d f$ and $\seg ab
\cong \seg df$, and choose the point $g \equiv \pi_{de}(f)$. Define $\seg ab
\star \angle cde \equiv \seg dg$.

\theorem 5.37.

\item{(i)} $\forall^\# a,b\ \forall^\# a',b'\ \forall\angle cde,
\angle{c'}{d'}{e'}\ ( \seg ab \star \angle cde \incong \seg{a'}{b'} \star
\angle{c'}{d'}{e'} \imp \seg ab \incong \seg{a'}{b'} \OR \angle cde \incong
\angle{c'}{d'}{e'})$

\item{(ii)} $\forall^\# a,b\ \forall^\# c,d\ \seg ab \star \angle cdc \cong
\seg ab$

\item{(iii)} $\forall l\ \forall a,b,c\ (a \apart b,c \and b,c \in l \and l
\perp_c ac \imp \seg ab \star \angle bac \equiv \seg ac)$

\item{(iv)} $\forall^\# a,b\ \forall^\# a',b'\ \forall\angle cde\ (\seg ab
\shorter \seg{a'}{b'} \and \angle cde \acute \imp \seg ab \star \angle cde
\shorter \seg{a'}{b'} \star \angle cde)$

\item{(v)} $\forall^\# a,b\ \forall \angle cde\ \forall a',b'\ (\angle cde
\acute \and \seg ab \star \angle cde \cong \seg{a'}{b'} \imp a' \apart b')$

\indentedlayout{

\proof

(i)

Consider any points $a,b,a',b'$ such that $a \apart b$ and $a' \apart b'$, and
any angles $\angle cde,\angle{c'}{d'}{e'}$, such that $\seg ab \star \angle cde
\incong \seg{a'}{b'} \star \angle{c'}{d'}{e'}$.

\ind By theorem~4.3(iv) choose the point $f$ such that $c \sim_d f$ and $\seg
ab \cong \seg df$.

\ind By theorem~4.64(i) choose the plane $P$ such that $f \in P$ and $P \perp
de$.

\ind By theorem~4.49(iii) choose the point $g$ such that $P \perp_g de$.

\ind Thus $g \equiv \pi_{de}(f)$ and $\seg ab \star \angle cde \equiv \seg dg$.

\ind Similarly, by theorem~4.3(iv) choose the point $f'$ such that $c'
\sim_{d'} f'$ and $\seg{a'}{b'} \cong \seg{d'}{f'}$.

\ind By theorem~4.64(i) choose the plane $P'$ such that $f' \in P'$ and $P'
\perp d'e'$.

\ind By theorem~4.49(iii) choose the point $g'$ such that $P' \perp_{g'} d'e'$.

\ind Thus $g' \equiv \pi_{d'e'}(f')$ and $\seg{a'}{b'} \star
\angle{c'}{d'}{e'} \equiv \seg{d'}{g'}$.

\ind Then $d \apart f$ and $d' \apart f'$.

\ind By hypothesis, $\seg dg \incong \seg{d'}{g'}$,

\ind so $\seg dg \incong \seg df \OR \seg df \incong \seg{d'}{f'} \OR
\seg{d'}{f'} \incong \seg{d'}{g'}$.

\ind Suppose $\seg dg \incong \seg df$.

\iind Then $g \apart f$,

\iind so $fg \perp_g de$,

\iind and by theorem~4.70(ii) $f \out de$,

\iind so $d,e,f$ are contralinear,

\iind so by theorem~4.22 $\angle fde \incong \angle{f'}{d'}{e'}$ or $d',e',f'$
are contralinear.

\iind Suppose $d',e',f'$ are contralinear.

\iiind Then $f' \out d'e'$,

\iiind so by theorem~4.70(ii) $f' \apart g'$,

\iiind so $f'g' \perp_{g'} d'e'$.

\iiind Since $\seg dg \incong \seg{d'}{g'}$ we have $\seg dg \incong \seg dd
\OR \seg dd \incong \seg{d'}{g'}$,

\iiind so by theorem~4.4(ii,iv) (positive line segments) $d \apart g \OR d'
\apart g'$,

\iiind so $e \sim_{d,de} g \OR e \simapart_{d,de} g \OR
e' \sim_{d',d'e'} g' \OR e' \simapart_{d',d'e'} g'$.

\iiind Suppose $e \sim_{d,de} g$.

\iiiind Then $e \sim_d g$,

\iiiind so by theorem~4.62(i) $\angle fde$ is acute,

\iiiind so by theorem~4.37(vi) $\angle fde \smaller \angle{f'}{d'}{e'} \OR
\angle{f'}{d'}{e'} \acute$.

\iiiind Suppose $\angle{f'}{d'}{e'}$ is acute.

\iiiiind By theorem~4.62(i) $e' \sim_{d'} g'$.

\iiiiind Now, $d \apart g$ and $d' \apart g'$,

\iiiiind so $f \out de = dg$ and $f' \out d'e' = d'g'$,

\iiiiind so $f,d,g$ and $f',d',g'$ are contralinear.

\iiiiind An instance of theorem~4.34(iii) (angle-side-angle) is \newline
$\I dg \imp \I df \OR \angle fdg \incong \angle{f'}{d'}{g'} \OR \angle fgd
\incong \angle{f'}{g'}{d'}$.

\iiiiind However, $\angle fgd$ and $\angle{f'}{g'}{d'}$ are both right,

\iiiiind so by theorem~4.37(iii) $\angle fgd \cong \angle{f'}{g'}{d'}$.

\iiiiind Thus $\I df \OR \angle fdg \incong \angle{f'}{d'}{g'}$.

\iiiiind Since $e \sim_d g$ and $e' \sim_{d'} g'$, by theorem~2.62(iv) this is
equivalent to $\I df \OR \angle fde \incong \angle{f'}{d'}{e'}$.

\iiiind This shows that $\angle{f'}{d'}{e'} \acute \imp \I df \OR \angle fde
\incong \angle{f'}{d'}{e'}$.

\iiiind Combining the two cases, $\I df \OR \angle fde \incong
\angle{f'}{d'}{e'}$.

\iiind This shows that $e \sim_{d,de} g \imp \I df \OR
\angle fde \incong \angle{f'}{d'}{e'}$.

\iiind Similarly $e' \sim_{d',d'e'} g' \imp \I df \OR
\angle fde \incong \angle{f'}{d'}{e'}$.

\iiind Suppose $e \simapart_{d,de} g$.

\iiiind Thus $\B(e,d,g)$,

\iiiind so by theorem~4.62(ii) $\angle fde$ is obtuse,

\iiiind so by theorem~4.37(vii) $\angle fde \bigger \angle{f'}{d'}{e'} \OR
\angle{f'}{d'}{e'} \obtuse$.

\iiiind Suppose $\angle{f'}{d'}{e'}$ is obtuse.

\iiiiind By theorem~4.62(ii) $\B(e',d',g')$.

\iiiiind Now, $d \apart g$ and $d' \apart g'$,

\iiiiind so $f \out de = dg$ and $f' \out d'e' = d'g'$,

\iiiiind so $f,d,g$ and $f',d',g'$ are contralinear.

\iiiiind An instance of theorem~4.34(iii) (angle-side-angle) is \newline
$\I dg \imp \I df \OR \angle fdg \incong \angle{f'}{d'}{g'} \OR \angle fgd
\incong \angle{f'}{g'}{d'}$.

\iiiiind However, $\angle fgd$ and $\angle{f'}{g'}{d'}$ are both right,

\iiiiind so by theorem~4.37(iii) $\angle fgd \cong \angle{f'}{g'}{d'}$.

\iiiiind Thus $\I df \OR \angle fdg \incong \angle{f'}{d'}{g'}$.

\iiiiind Theorem~4.31(i) (supplementary angles) gives \newline
$\angle fdg \incong \angle{f'}{d'}{g'} \imp \angle fde \incong
\angle{f'}{d'}{e'}$.

\iiiiind so $\I df \OR \angle fde \incong \angle{f'}{d'}{e'}$.

\iiiind This shows that $\angle{f'}{d'}{e'} \obtuse \imp \I df \OR \angle fde
\incong \angle{f'}{d'}{e'}$.

\iiiind Combining the two cases, $\I df \OR \angle fde \incong
\angle{f'}{d'}{e'}$.

\iiind This shows that $e \simapart_{d,de} g \imp \I df \OR \angle fde \incong
\angle{f'}{d'}{e'}$.

\iiind Similarly $e' \simapart_{d',d'e'} g' \imp \I df \OR \angle fde \incong
\angle{f'}{d'}{e'}$.

\iiind Hence in all four cases $\I df \OR \angle fde \incong
\angle{f'}{d'}{e'}$.

\iind This shows that $d',e',f' \cl \imp \I df \OR \angle fde \incong
\angle{f'}{d'}{e'}$.

\iind Hence in both cases $\I df \OR \angle fde \incong \angle{f'}{d'}{e'}$.

\ind This shows that $\seg dg \incong \seg df \imp \I df \OR \angle fde \incong
\angle{f'}{d'}{e'}$.

\ind Similarly $\seg{d'}{f'} \incong \seg{d'}{g'} \imp \I df \OR \angle fde
\incong \angle{f'}{d'}{e'}$.

\ind Hence in all three cases $\I df \OR \angle fde \incong \angle{f'}{d'}{e'}$.

\ind Recall that $\seg ab \cong \seg df$ and $\seg{a'}{b'} \cong \seg{d'}{f'}$;

\ind and $c \sim_d f$ and $c' \sim_{d'} f'$, so by theorem~2.62(iv) $\angle fde
= \angle cde$ and $\angle{f'}{d'}{e'} = \angle{c'}{d'}{e'}$;

\ind so $\I ab \OR \angle cde \incong \angle{c'}{d'}{e'}$.

This shows that $\forall^\# a,b\ \forall^\# a',b'\ \forall\angle cde,
\angle{c'}{d'}{e'}\ ( \seg ab \star \angle cde \incong \seg{a'}{b'} \star
\angle{c'}{d'}{e'} \imp \seg ab \incong \seg{a'}{b'} \OR \allowbreak \angle cde
\incong \angle{c'}{d'}{e'})$.

\medbreak

(ii)

Consider any points $a,b,c,d$ such that $a \apart b$ and $c \apart d$.

\ind By theorem~4.3(iv) choose the point $f$ such that $c \sim_d f$ and $\seg
ab \cong \seg df$.

\ind Then $f \in cd$, so by theorem~4.70(i) $\pi_{cd}(f) = f$,

\ind so $\seg ab \star \angle cdc \equiv \seg df \cong \seg ab$.

This shows that $\forall^\# a,b\ \forall^\# c,d\ \seg ab \star \angle cdc \cong
\seg ab$.

\medbreak

(iii)

Consider any line $l$ and any points $a,b,c$ such that $a \apart b,c$ and $b,c
\in l$ and $l \perp_c ac$.

\ind By theorem~4.50(ii) choose the plane $P$ such that $P \perp_c ac$.

\ind By theorem~4.55(i) $l \liesin P$,

\ind so $b \in P$,

\ind so $\pi_{ac}(b) \equiv c$,

\ind so $\seg ab \star \angle bac \equiv \seg ac$.

This shows that $\forall l\ \forall a,b,c\ (a \apart b,c \and b,c \in l \and l
\perp_c ac \imp \seg ab \star \angle bac \equiv \seg ac)$.

\medbreak

(iv)

Consider any separate points $a,b$ and separate points $a',b'$ such that $\seg
ab \shorter \seg{a'}{b'}$, and any acute angle $\angle cde$.

\ind By theorem~4.3(iv) choose the point $f$ such that $c \sim_d f$ and $\seg
ab \cong \seg df$,

\ind and the point $f'$ such that $c \sim_d f'$ and $\seg{a'}{b'} \cong \seg
d{f'}$,

\ind and choose the points $g \equiv \pi_{de}(f)$ and $g' \equiv \pi_{de}(f')$.

\ind Thus $\seg dg \equiv \seg ab \star \angle cde$ and $\seg d{g'} \equiv
\seg{a'}{b'} \star \angle cde$.

\ind Now, $\seg df \cong \seg ab \shorter \seg{a'}{b'} \cong \seg d{f'}$ and
$f \sim_d c \sim_d f'$,

\ind so by theorem~4.3(v) $\B(d,f,f')$.

\ind By axiom~4.2 choose a point $e^*$ such that $\B(e,d,e^*)$ and $\seg de
\cong \seg d{e^*}$.

\ind By theorem~4.47(i) choose the mediator plane $P$ of $e$ and $e^*$.

\ind By theorem~4.50(i) $P \perp_d ee^* = de$.

\ind Since $\angle cde$ is acute, $\angle cde \smaller \angle cd{e^*}$,

\ind so by theorem~4.24(i) (side-side-side) $\seg ce \shorter \seg c{e^*}$,

\ind so by theorem~4.47(iii) $e \sim_P c$,

\ind so $c \out P$,

\ind so by theorem~4.70(iii) $\pi_{de}(c) \apart \pi_{de}(d)$.

\ind Hence by theorem~4.71(iv) $\B(\pi_{de}(d),\pi_{de}(f),\pi_{de}(f'))$,

\ind i.e., $\B(d,g,g')$,

\ind so by theorem~4.3(ii) $\seg dg \shorter \seg d{g'}$,

\ind i.e., $\seg ab \star \angle cde \shorter \seg{a'}{b'} \star \angle cde$.

This shows that $\forall^\# a,b\ \forall^\# a',b'\ \forall\angle cde\ (\seg ab
\shorter \seg{a'}{b'} \and \angle cde \acute \imp \seg ab \star \angle cde
\shorter \seg{a'}{b'} \star \angle cde)$.

\medbreak

(v)

Consider any separate points $a,b$, any acute angle $\angle cde$, and any points
$a',b'$ such that $\seg ab \star \angle cde \cong \seg{a'}{b'}$.

\ind Choose a point $h$ such that $\B(a,h,b)$.

\ind By theorem~4.3(ii) $\seg ah \shorter \seg ab$,

\ind so by part~(iv) $\seg ah \star \angle cde \shorter \seg ab \star \angle
cde \cong \seg{a'}{b'}$,

\ind so by theorem~4.4(i) (positive line segments) $a' \apart b'$.

This shows that $\forall^\# a,b\ \forall \angle cde\ \forall a',b'\ (\angle cde
\acute \and \seg ab \star \angle cde \cong \seg{a'}{b'} \imp a' \apart b')$.
\qed }

\theorem 5.38.
$$\eqalign{
\forall^\# a,b\
\forall\angle{c_1}{d_1}{e_1},\angle{c_2}{d_2}{e_2}\
(&\angle{c_1}{d_1}{e_1},\angle{c_2}{d_2}{e_2} \acutes \imp \cr
&(\seg ab \star
\angle{c_1}{d_1}{e_1}) \star \angle{c_2}{d_2}{e_2} \cong (\seg ab \star
\angle{c_2}{d_2}{e_2}) \star \angle{c_1}{d_1}{e_1})
}$$

\indentedlayout{

\proof

Consider any separate points $a,b$ and any acute angles
$\angle{c_1}{d_1}{e_1},\angle{c_2}{d_2}{e_2}$.

\ind Suppose $e_1 \in c_1d_1$.

\iind Then $e_1 \sim_{d_1,c_1d_1} c_1 \OR e_1 \simapart_{d_1,c_1d_1} c_1$.

\iind Suppose $e_1 \simapart_{d_1,c_1d_1} c_1$.

\iiind Then $\B(e_1,d_1,c_1)$,

\iiind so by theorem~4.37(xiii) $\angle{c_1}{d_1}{e_1}$ is obtuse,

\iiind contrary to hypothesis.

\iind This rules out $e_1 \simapart_{d_1,c_1d_1} c_1$,

\iind so in fact $e_1 \sim_{d_1,c_1d_1} c_1$,

\iind so $e_1 \sim_{d_1} c_1$,

\iind so by theorem~2.62(iv) $\angle{c_1}{d_1}{e_1} = \angle{c_1}{d_1}{c_1}$,

\iind so
$$\eqqalign\quad{
(\seg ab \star \angle{c_1}{d_1}{e_1}) \star \angle{c_2}{d_2}{e_2}
&\cong (\seg ab \star \angle{c_1}{d_1}{c_1}) \star \angle{c_2}{d_2}{e_2}
&\text{by theorem~5.37(i)}\cr
&\cong \seg ab \star \angle{c_2}{d_2}{e_2}
&\text{by theorem~5.37(i,ii)}\cr
&\cong (\seg ab \star \angle{c_2}{d_2}{e_2}) \star \angle{c_1}{d_1}{c_1}
&\text{by theorem~5.37(ii)}\cr
&\cong (\seg ab \star \angle{c_2}{d_2}{e_2}) \star \angle{c_1}{d_1}{e_1}
&\text{by theorem~5.37(i).}\cr
}$$

\ind This shows that $e_1 \in c_1d_1 \imp
(\seg ab \star \angle{c_1}{d_1}{e_1}) \star \angle{c_2}{d_2}{e_2} \cong (\seg ab
\star \angle{c_2}{d_2}{e_2}) \star \angle{c_1}{d_1}{e_1}$.

\ind Similarly $e_2 \in c_2d_2 \imp
(\seg ab \star \angle{c_1}{d_1}{e_1}) \star \angle{c_2}{d_2}{e_2} \cong (\seg ab
\star \angle{c_2}{d_2}{e_2}) \star \angle{c_1}{d_1}{e_1}$.

\ind Suppose $e_1 \out c_1d_1$ and $e_2 \out c_2d_2$.

\iind By theorem~1.4(iii) choose a point $d_0$ such that $d_0 \out ab$.

\iind Choose the plane $P \equiv abd_0$.

\iind By theorem~4.99(iii) choose the point $c$ such that $c \simapart_{ab,P}
d_0$ and $\angle acb$ is right and $\angle bac \cong \angle{c_1}{d_1}{e_1}$,

\iind and choose the point $d$ such that $d \simapart_{ab,P} c$ and $\angle adb$
is right and $\angle bad \cong \angle{c_2}{d_2}{e_2}$.

\iind Note that $c,d \in P$ and $d,c \out ab$, so $\apart\!(a,b,c,d)$.

\iind By theorem~4.62(v) $\angle bac$ and $\angle bad$ are acute,

\iind so by theorem~4.102(v) $(\angle cab,\angle bad)$ is subsupplementary,

\iind so by theorem~4.102(ii) $c \sim_{ad,P} b$ and $b \sim_{ac,P} d$,

\iind so $d \out ac$,

\iind so $a \out cd$,

\iind so by theorem~4.42 choose the point $e\from cd$ such that $ae \perp_e cd$.

\iind By theorem~4.38 choose the midpoint $f$ of $a$ and $b$, giving $\B(a,f,b)$
and $\seg af \cong \seg bf$.

\iind Since $\angle acb$ and $\angle adb$ are right, theorem~5.19(iv) gives
$\seg af \cong \seg cf,\seg df$.

\iind Hence by theorem~5.22(iii) $\angle acd \cong \angle abd$.~(1)

\iind Since $d \simapart_{ab,P} c$ theorem~4.107(vii) gives $a \simapart_{cd,P}
b$,

\iind so since $b \sim_{ac,P} d$ theorem~4.30(ii) gives $\angle acd \smaller
\angle acb$,

\iind so $\angle acd$ is acute,

\iind so since $ae \perp_e cd$ theorem~4.62(i) gives $d \sim_c e$,

\iind so, by theorem~2.62(iv) and (1), $\angle ace = \angle acd \cong \angle
abd$.

\iind Since $e \apart c$, $\angle aec$ is right,

\iind so by theorem~4.37(iii) $\angle aec \cong \angle adb$.

\iind Hence by theorem~5.14(ii) $\angle cae \cong \angle bad \cong
\angle{c_2}{d_2}{e_2}$.

\iind Similarly, swapping $c$ and $d$, we show that $\angle aed$ is right and
$\angle dae \cong \angle bac \cong \angle{c_1}{d_1}{e_1}$.

\iind Hence, since $bc \perp_c ac$, $bd \perp_d ad$, $ce \perp_e ae$ and $de
\perp_e ae$, theorem~5.37(iii) gives
$$\eqalign{
\seg ab \star \angle bac &\cong \seg ac \cr
\seg ab \star \angle bad &\cong \seg ad \cr
\seg ac \star \angle cae &\cong \seg ae \cong \seg ad \star \angle dae,
}$$

\iind so by theorem~5.37(i)
$$\eqalign{
(\seg ab \star \angle{c_1}{d_1}{e_1}) \star \angle{c_2}{d_2}{e_2}
&\cong (\seg ab \star \angle bac) \star \angle cae \cr
&\cong \seg ac \star \angle cae
\cong \seg ae
\cong \seg ad \star \angle dae \cr
&\cong (\seg ab \star \angle bad) \star \angle dae \cr
&\cong (\seg ab \star \angle{c_2}{d_2}{e_2}) \star \angle{c_1}{d_1}{e_1}.
}$$

\ind This shows that $e_1 \out c_1d_1 \and e_2 \out c_2d_2 \imp
(\seg ab \star \angle{c_1}{d_1}{e_1}) \star \angle{c_2}{d_2}{e_2} \cong (\seg ab
\star \angle{c_2}{d_2}{e_2}) \star \angle{c_1}{d_1}{e_1}$.

\ind Hence by theorem~0.1 $(\seg ab \star \angle{c_1}{d_1}{e_1}) \star
\angle{c_2}{d_2}{e_2} \cong (\seg ab \star \angle{c_2}{d_2}{e_2}) \star
\angle{c_1}{d_1}{e_1}$.

This shows that $\forall^\# a,b\
\forall\angle{c_1}{d_1}{e_1},\angle{c_2}{d_2}{e_2}\
(\angle{c_1}{d_1}{e_1},\angle{c_2}{d_2}{e_2} \acutes \imp (\seg ab \star
\angle{c_1}{d_1}{e_1}) \star \angle{c_2}{d_2}{e_2} \cong (\seg ab \star
\angle{c_2}{d_2}{e_2}) \star \angle{c_1}{d_1}{e_1})$. \qed }

\theorem 5.39. (Pascal's theorem)
$$\eqalign{
\forall^\#l,l'\ \forall o\from l,l'\ \forall a,b,c\from l\
\forall a',b',c'\from l'\ (&a \sim_o b,c \and a' \sim_o b',c' \and
bc' \preparallel b'c \and ac' \preparallel a'c
\cr&
\imp ab' \preparallel a'b)
}$$

\medskip\f
(We shall prove the same theorem again for Archimedean Euclidean incidence-order
geometries in theorem~6.3.)

\indentedlayout{

\proof

Consider any lines $l,l'$ such that $l \apart l'$, any point $o \from l,l'$, any
points $a,b,c\from l$ such that $a \sim_o b,c$, and any points $a',b',c'\from
l'$ such that $a' \sim_o b',c'$, with $bc' \preparallel b'c$ and $ac'
\preparallel a'c$.

\ind Then $l \meets_o l'$,

\ind and $a,b,c,a',b',c' \apart o$,

\ind so $a,b,c \out l'$ and $a',b',c' \out l$ and $a,b,c \apart a',b',c'$.

\ind Since $a \out oa'$ choose the plane $P \equiv oaa'$.

\ind Then $l,l' \liesin P$ and $o,a,b,c,a',b',c' \in P$.

\ind Since $b' \out l = oc$ we have $o \out b'c$,

\ind and similarly $o \out bc',a'c,ac',a'b,ab'$,

\ind so by theorem~4.42 choose the points $d,e,f$ such that $od \perp_d b'c$ and
$oe \perp_e a'c$ and $of \perp_f a'b$.

\ind Then $d,e,f \in P$.

\ind Choose the angles $\lambda \equiv \angle{b'}od$ and $\lambda' \equiv
\angle cod$ and $\mu \equiv \angle{a'}oe$ and $\mu' \equiv \angle coe$ and $\nu
\equiv \angle {a'}of$ and $\nu' \equiv \angle bof$.

\ind Since $o \apart d,b'$ and $od \perp_d b'c$, theorem~4.62(iv) tells us
that $\lambda$ is acute,

\ind and similarly $\lambda',\mu,\mu',\nu,\nu'$ are acute.

\ind By theorem~5.37(iii)
$$\eqalignno{
\seg o{b'} \star \lambda \equiv \seg o{b'} \star \angle{b'}od &\cong \seg od
\cong \seg oc \star \angle cod \equiv \seg oc \star \lambda' &(1)\cr
\seg o{a'} \star \mu \equiv \seg o{a'} \star \angle{a'}oe &\cong \seg oe
\cong \seg oc \star \angle coe \equiv \seg oc \star \mu' &(2)\cr
\seg o{a'} \star \nu \equiv \seg o{a'} \star \angle{a'}of &\cong \seg of
\cong \seg ob \star \angle bof \equiv \seg ob \star \nu'. &(3)
}$$

\ind Since $od \perp b'c$ and $b'c \preparallel bc'$, theorem~5.9(ii) gives
$od \perp bc'$;

\ind so choose the point $d'$ such that $od \perp_{d'} bc'$.

\ind Since $oe \perp a'c$ and $a'c \preparallel ac'$, theorem~5.9(ii) gives
$oe \perp ac'$;

\ind so choose the point $e'$ such that $oe \perp_{e'} ac'$.

\ind By theorem~4.44 choose the line $l_0 \liesin P$ such that $od \perp_o l_0$.

\ind Since $o \in l_0$ and $o \out bc',b'c$, we have $l_0 \apart bc',b'c$,

\ind so since $od \perp l_0,bc',b'c$ theorem~4.59(i) gives $l_0 \parallel
bc',b'c$,

\ind so by theorem~2.37(ii) $b \sim_{l_0P} d'$ and $c \sim_{l_0P} d$.

\ind Since $l_0 \parallel b'c$ we have $c,d \out l_0$,

\ind so $l,od \apart l_0$,

\ind so since $b \sim_o c$ theorem~2.23(vi) gives $b \sim_{l_0P} c$.

\ind Hence $d \sim_{l_0P} c \sim_{l_0P} b \sim_{l_0P} d'$,

\ind so by theorem~2.23(vi) again $d \sim_o d'$.

\ind Similarly we show $e \sim_o e'$.

\ind So
$$\eqqalign\ {
&\seg o{c'} \star \lambda &\cr
&\equiv \seg o{c'} \star \angle{b'}od &\cr
&\cong \seg o{c'} \star \angle{c'}o{d'}
&\text{by theorem~5.37(i), theorem~2.62(iv), since $b' \sim_o c' \and d
\sim_o d'$}\cr
&\cong \seg o{d'} &\text{by theorem~5.37(iii), since $bc' \perp_{d'} od =
od'$}\cr
&\cong \seg ob \star \angle bo{d'}
&\text{by theorem~5.37(iii), since $bc' \perp_{d'} od = od'$}\cr
&\cong \seg ob \star \angle cod
&\text{by theorem~5.37(i), theorem~2.62(iv), since $b \sim_o c \and d' \sim_o
d$}\cr
&\equiv \seg ob \star \lambda', &(4)\cr
}$$

\ind and
$$\eqqalign\ {
&\seg o{c'} \star \mu &\cr
&\equiv \seg o{c'} \star \angle{a'}oe &\cr
&\cong \seg o{c'} \star \angle{c'}o{e'}
&\text{by theorem~5.37(i), theorem~2.62(iv), since $a' \sim_o c' \and e \sim_o
e'$}\cr
&\cong \seg o{e'}
&\text{by theorem~5.37(iii), since $ac' \perp_{e'} oe'$}\cr
&\cong \seg oa \star \angle ao{e'}
&\text{by theorem~5.37(iii), since $ac' \perp_{e'} oe'$}\cr
&\cong \seg oa \star \angle coe
&\text{by theorem~5.37(i), theorem~2.62(iv), since $a \sim_o c \and e' \sim_o
e$}\cr
&\equiv \seg oa \star \mu'. &(5)\cr
}$$

\ind Hence
$$\eqqalign\quad{
((\seg o{b'} \star \nu) \star \mu') \star \lambda
&\cong ((\seg o{b'} \star \lambda) \star \mu') \star \nu
&\text{by theorem~5.38}\cr
&\cong ((\seg oc \star \lambda') \star \mu') \star \nu
&\text{by (1) and theorem~5.37(i)}\cr
&\cong ((\seg oc \star \mu') \star \lambda') \star \nu
&\text{by theorem~5.38}\cr
&\cong ((\seg o{a'} \star \mu) \star \lambda') \star \nu
&\text{by (2) and theorem~5.37(i)}\cr
&\cong ((\seg o{a'} \star \nu) \star \mu) \star \lambda'
&\text{by theorem~5.38}\cr
&\cong ((\seg ob \star \nu') \star \mu) \star \lambda'
&\text{by (3) and theorem~5.37(i)}\cr
&\cong ((\seg ob \star \lambda') \star \mu) \star \nu'
&\text{by theorem~5.38}\cr
&\cong ((\seg o{c'} \star \lambda) \star \mu) \star \nu'
&\text{by (4) and theorem~5.37(i)}\cr
&\cong ((\seg o{c'} \star \mu) \star \lambda) \star \nu'
&\text{by theorem~5.38}\cr
&\cong ((\seg oa \star \mu') \star \lambda) \star \nu'
&\text{by (5) and theorem~5.37(i)}\cr
&\cong ((\seg oa \star \nu') \star \mu') \star \lambda
&\text{by theorem~5.38,}\cr
}$$

\ind so by theorem~5.37(iv) $(\seg o{b'} \star \nu) \star \mu' \cong
(\seg oa \star \nu') \star \mu'$,

\ind and so $\seg o{b'} \star \nu \cong \seg oa \star \nu'$.~(6)

\ind By theorem~4.64(ii) choose the line $n_1 \liesin P$ such that $a \in n_1$
and $n_1 \perp of$,

\ind and the line $n_2 \liesin P$ such that $b' \in n_2$ and $n_2 \perp of$.

\ind Choose the point $a^*$ such that $n_1 \perp_{a^*} of$ and the point $b^*$
such that $n_2 \perp_{b^*} of$.

\ind By theorem~4.44 choose the line $m_0\liesin P$ such that $m_0 \perp_o of$.

\ind By theorem~4.41(i) $m_0 \apart of$.

\ind Since $o \out a'b$ we have $m_0 \apart a'b$,

\ind so since $m_0, a'b \perp of$ theorem~4.59(i) gives $m_0 \parallel a'b$,

\ind so by theorem~2.30 $b,a',f \out m_0$,

\ind so $l,l',of \apart m_0$,

\ind so $l \meets_o m_0$ and $l' \meets_o m_0$,

\ind so $a,b' \out m_0$,

\ind so $n_1,n_2 \apart m_0$,

\ind so since $n_1,n_2,m_0 \perp of$ theorem~4.59(i) gives
$n_1,n_2 \parallel m_0$,

\ind so $a^*,b^* \apart o$,

\ind so
$$\eqqalign\quad{
a^* &\sim_{m_0P} a &\text{by theorem~2.37(ii), since $n_1 \parallel m_0$}\cr
&\sim_{m_0P} b
&\text{by theorem~2.23(vi), since $a \sim_o b$ and $l \apart m_0$}\cr
&\sim_{m_0P} f \sim_{m_0P} a'
&\text{by theorem~2.37(ii), since $a'b \parallel m_0$}\cr
&\sim_{m_0P} b' &\text{by theorem~2.23(vi), since $a' \sim_o b'$ and $l' \apart
m_0$}\cr
&\sim_{m_0P} b^* &\text{by theorem~2.37(ii), since $n_2 \parallel m_0$,}\cr
}$$

\ind so since $of \apart m_0$ theorem~2.23(vi) gives $a^* \sim_o f \sim_o b^*$.

\ind So
$$\eqqalign{}{
&\seg o{a^*} &\cr
&\cong \seg oa \star \angle ao{a^*}
&\text{by theorem~5.37(iii), since $a^* \apart o$ and $n_1 \perp_{a^*} of =
oa^*$}\cr
&\cong \seg oa \star \angle bof
&\text{by theorem~5.37(i), theorem~2.62(iv), since $a \sim_o b \and a^* \sim_o
f$}\cr
&\cong \seg o{b'} \star \angle{a'}of &\text{by (6)}\cr
&\cong \seg o{b'} \star \angle{b'}o{b^*}
&\text{by theorem~5.37(i), theorem~2.62(iv), since $a' \sim_o b' \and f
\sim_o b^*$}\cr
&\cong \seg o{b^*}
&\text{by theorem~5.37(iii), since $b^* \apart o$ and $n_2 \perp_{b^*} of =
ob^*$,}\cr
}$$

\ind so by theorem~4.3(iii) $a^* = b^*$,

\ind so, since $n_1 \perp_{a^*} of$ and $n_2 \perp_{b^*} of$, theorem~4.41(v)
gives $n_1=n_2$,

\ind so $a,b' \in n_1$,

\ind so $ab' = n_1 \perp of$.

\ind Since $ab',a'b \perp of$ theorem~5.9(ii) gives $ab' \preparallel a'b$.

This shows that $\forall^\#l,l'\ \forall o\from l,l'\ \forall a,b,c\from l\
\forall a',b',c'\from l'\ (a \sim_o b,c \and a' \sim_o b',c' \and {bc'
\preparallel b'c} \and {ac' \preparallel a'c} \imp ab' \preparallel a'b)$. \qed
}

\bigbreak\f
The use of Pascal's theorem is in the following theorem about proportions, which
is a sort of twisted version of theorem~3.33(vii) and theorem~3.35(viii).

\theorem 5.40.

\item{(i)} $\forall\u,\v,\w,\x,\y,\z\ (\u \isosense \v,\w \and \propA\v\w\x\y
\and \propA\u\v\y\z \imp \propA\u\w\x\z)$

\item{(ii)} $\forall\u,\v,\w,\x,\y,\z\ (\u \isosense \v,\w \and
\propB\v\w\x\y \and \propB\u\v\y\z \imp \propB\u\w\x\z)$

\indentedlayout{

\proof

(i)

Consider any vectors $\u,\v,\w,\x,\y,\z$ such that $\u \isosense \v,\w$ and
$\propA\v\w\x\y$ and $\propA\u\v\y\z$.

\ind Since $\u \isosense \v$ choose points $o,a,b$ such that $\u = \vec oa$
and $\v = \vec ob$ and $a \sim_o b$.

\ind By theorem~3.25(i) choose the points $c,a',b',c'$ such that $\w = \vec
oc$ and $\z = \vec o{a'}$ and $\y = \vec o{b'}$ and $\x = \vec o{c'}$.

\ind Since $\u \isosense \w$ we have $a \sim_o c$.

\ind By theorem~3.33(iv) $\x \isosense \y \isosense \z$, so $c' \sim_o b',a'$.

\ind Define the lines $l \equiv oa = ob = oc$ and $l' \equiv oa' = ob' = oc'$.

\ind Then $\u \propto \w$ and $\x \propto \z$.

\ind Since $\v \propapart \x$ we have $ob \apart oc'$, i.e., $l \apart l'$,

\ind so $l \meets_o l'$,

\ind so $c' \out l = oa$, i.e., the points $o,a,c'$ are contralinear,

\ind so $\u \propapart \x$.

\ind Since $a,b,c \out l' = oa' = ob' = oc'$ we have $a,b,c \apart a',b',c'$.

\ind Also $\vec b{c'} = \x-\v \propto \y-\w = \vec c{b'}$,

\ind so $bc' \preparallel cb'$.

\ind Similarly $\vec a{b'} = \y-\u \propto \z-\v = \vec b{a'}$,

\ind so $ab' \preparallel ba'$.

\ind Hence by Pascal's theorem (theorem~5.39) $ca' \preparallel ac'$,

\ind so $\z-\w = \vec c{a'} \propto \vec a{c'} = \x-\u$.

\ind Thus $\propA\u\w\x\z$.

This shows that $\forall\u,\v,\w,\x,\y,\z\ (\u \isosense \v,\w \and
\propA\v\w\x\y \and \propA\u\v\y\z \imp \propA\u\w\x\z)$.

\medbreak

(ii)

Consider any vectors $\u,\v,\w,\x,\y,\z$ such that $\u \isosense \v,\w$ and
$\propB\v\w\x\y$ and $\propB\u\v\y\z$.

\ind Then $\u,\v,\w,\x,\y,\z \apart \0$.

\ind Since $\propB\v\w\x\y$ choose vectors $\v^*,\w^*$ such that
$\propA\v\w{\v^*}{\w^*}$ and $\propA{\v^*}{\w^*}\x\y$.

\ind We have $\u \propto \v$ and $\v^* \apart \0$,

\ind so by theorem~3.35(i,vii) choose the vector $\u^*$ such that
$\propB\u\v{\u^*}{\v^*}$.

\ind Then $\u^* \apart \0$,

\ind and by theorem~3.35(viii,xii) $\propB\u\w{\u^*}{\w^*}$.

\ind By theorem~3.35(v) $\u^* \isosense \v^*,\w^*$.

\ind Also by theorem~3.35(x,xi) $\propB{\u^*}{\v^*}\y\z$,

\ind and $\u^* \propto \v^* \propapart \x \propto \y$,

\ind so by theorem~3.35(xii) $\propA{\u^*}{\v^*}\y\z$.

\ind Together with $\propA{\v^*}{\w^*}\x\y$ this implies by part~(i)
$\propA{\u^*}{\w^*}\x\z$,

\ind so by theorem~3.35(xii) $\propB{\u^*}{\w^*}\x\z$.

\ind Together with $\propB\u\w{\u^*}{\w^*}$ this implies by theorem~3.35(xi)
$\propB\u\w\x\z$.

This shows that $\forall\u,\v,\w,\x,\y,\z\ (\u \isosense \v,\w \and
\propB\v\w\x\y \and \propB\u\v\y\z \imp \propB\u\w\x\z)$. \qed }

\bigbreak\f
With this theorem we can now prove that multiplication of vector ratios and
directed vector ratios is commutative -- something that we were unable to do in
Euclidean incidence-order geometry (chapter~3). Together with theorem~3.49, this
shows that the system of directed vector ratios $\DVR \equiv
(DVR,=,\apart,<,{\le,}0,1,+,-,\times)$ is a substantial ordered field.

\theorem 5.41.

\item{(i)} $\forall A,B:VR\ AB = BA$

\item{(ii)} $\forall x,y:DVR\ xy = yx$

\indentedlayout{

\proof

(i)

Consider any vector ratios $A \equiv (\u,\v)$ and $B \equiv (\x,\y)$.

\ind Choose the vector $\u'$ such that $\propB\u\v{\u'}\x$.

\ind Then $AB \equiv (\u',\y)$.

\ind Choose the vector $\x'$ such that $\propB\x\y{\x'}\u$.

\ind Then $BA \equiv (\x',\v)$.

\ind By theorem~3.35(x) $\propB{\u'}\x\u\v$,

\ind and $\u' \isosense \x \isosense \y$,

\ind so by theorem~5.40(ii) $\propB{\u'}\y{\x'}\v$,

\ind so $AB \equiv (\u',\y) = (\x',\v) \equiv BA$.

This shows that $\forall A,B:VR\ AB = BA$.

\medbreak

(ii)

Consider any directed vector ratios $x \equiv (A,B)$ and $y \equiv (C,D)$.

\ind Then $xy \equiv (AC+BD, AD+BC) = (CA+DB, CB+DA) \equiv yx$.

This shows that $\forall x,y:DVR\ xy = yx$. \qed }

\subhead{5.8. The Euclidean length-measurement function}
There are two independent approaches to the theory of measurement: one in
Euclidean incidence-order-congruence geometry (defined here) and the other in
Archimedean incidence-order-congruence geometry (see \S6.2). Both involve
measuring the length of one line segment relative to another. The two theories
will be unified in \S6.4 in Archimedean Euclidean incidence-order-congruence
geometry.

\defn Define the (Euclidean) \i{length-measurement function} $M$, mapping a pair
of positive line segments to a directed vector ratio, by
$$ \forall A,B\ M^B_A \equiv +(\v,\u) $$
where $\mod\u \cong A$ and $\mod\v \cong B$ and $\u \isosense \v$. $M^B_A$ is
called the \i{measure} of $B$ relative to $A$.

(In this section the variables $A,B,C$ \dots\ range over positive line
segments.)

\theorem 5.42.

\item{(i)} $M$ is well-defined, up to equality, independent of the choice of
$\u,\v$.

\item{(ii)} $\forall x\from DVR\ (x > 0 \imp \forall A\ \exists B\ M^B_A = x)$

\indentedlayout{

\proof

(i)

Consider any positive line segments $A \equiv \seg ab$ and $B$.

\ind We may choose $\u \equiv \vec ab$, and $\v$ as the vector, given by
theorem~5.29(iii), such that $\u \isosense \v$ and $\mod\v \cong B$.

\ind This shows that $\u,\v$ can always be chosen.

\ind Consider any vectors $\u,\v,\u',\v'$ such that $\mod\u,\mod{\u'} \cong A$
and $\mod\v,\mod{\v'} \cong B$ and $\u \isosense \v$ and $\u' \isosense \v'$.

\iind Then by theorem~5.32(ii) $\propB\v\u{\v'}{\u'}$,

\iind so $(\v,\u) = (\v',\u')$ (as vector ratios),

\iind so $+(\v,\u) = +(\v',\u')$.

\ind This shows that $M^B_A$ is uniquely defined, up to equality.

This shows that $M$ is well-defined, up to equality.

\medbreak

(ii)

Consider any positive directed vector ratio $x$ and any positive line segment $A
\equiv \seg ab$.

\ind By theorem~3.46(vi) choose a vector ratio $(\v,\u)$ such that $x
= +(\v,\u)$.

\ind Thus $\v \isosense \u$ and so $\v \propto \u$.

\ind Choose the vector $\y \equiv \vec ab \apart \0$.

\ind By theorem~3.35(i) choose the vector $\z$ such that $\propB\u\v\y\z$.

\ind Then by theorem~3.35(vii,v) $\propB\v\u\z\y$ and $\z \isosense \y$,

\ind so $(\v,\u) = (\z,\y)$,

\ind so by theorem~3.46(i) $M^{\mod\z}_A \equiv +(\z,\y) = +(\v,\u) = x$.

\ind Thus $\exists B\ M^B_A = x$.

This shows that $\forall x\from DVR\ (x > 0 \imp \forall A\ \exists B\ M^B_A =
x)$. \qed }

\theorem 5.43.

\item{(i)} $\forall A,B\ M^B_A > 0$

\item{(ii)} $\forall A\ M^A_A = 1$

\item{(iii)} $\forall A,B,C\ (M^B_A < M^C_A \iff B \shorter C)$

\item{(iv)} $\forall A,B,C\ M^{B+C}_A = M^B_A + M^C_A$

\item{(v)} $\forall A,B\ \forall n:\Z^+\ M^{n\cdot B}_A = \rat n \, M^B_A$

\item{(vi)} $\forall A,B,C\ M^C_B M^B_A = M^C_A$

\item{(vii)} $\forall A,B\ M^B_A = (M^A_B)\inv$

\indentedlayout{

\proof

(i) This follows by theorem~3.46(iv).

\medbreak

(ii)

Consider any positive line segment $A$.

\ind Choose a vector $\u$ such that $\mod\u \cong A$.

\ind By definition $M^A_A \equiv +(\u,\u) = +\1 \equiv 1$.

This shows that $\forall A\ M^A_A = 1$.

\medbreak

(iii)

Consider any positive line segments $A,B,C$.

\ind Choose a vector $\u$ such that $\mod\u \cong A$,

\ind and by theorem~5.29(iii) choose the vectors $\v,\w$ such that
$\v,\w \isosense \u$ and $\mod\v \cong B$ and $\mod\w \cong C$.

\ind Then $\v \isosense \w$, so choose points $a,b,c$ such that $\v = \vec ab$
and $\w = \vec ac$ and $b \sim_a c$.

\ind By theorem~5.27(iii) $B \cong \mod\v \cong \seg ab$ and $C \cong \mod\w
\cong \seg ac$,

\ind so
$$\eqqalign\quad{
M^B_A < M^C_A
&\iff +(\v,\u) < +(\w,\u) &\cr
&\iff (\v,\u) < (\w,\u) &\text{by theorem~3.46(i)} \cr
&\iff \w-\v \isosense \u &\text{by theorem~3.42(viii)} \cr
&\iff \vec bc \isosense \vec ab &\text{since $\w-\v = \vec bc$ and $\u
\isosense \v = \vec ab$} \cr
&\iff \B(a,b,c) &\text{by theorem~3.31(iv)} \cr
&\iff \seg ab \shorter \seg ac &\text{by theorem~4.3(ii,v)} \cr
&\iff B \shorter C. &\cr
}$$

This shows that $\forall A,B,C\ (M^B_A < M^C_A \iff B \shorter C)$.

\medbreak

(iv)

Consider any positive line segments $A,B,C$.

\ind Choose a vector $\u$ such that $\mod\u \cong A$,

\ind and by theorem~5.29(iii) choose the vectors $\v,\w$ such that
$\v,\w \isosense \u$ and $\mod\v \cong B$ and $\mod\w \cong C$.

\ind Then $\v \isosense \w$, so by theorem~5.28(ii) $\mod{\v+\w} \cong
\mod\v + \mod\w \cong B + C$,

\ind and by theorem~3.31(v) $\v+\w \isosense \u$.

\ind By theorem~3.39(ii) $(\v+\w,\u) = (\v,\u) + (\w,\u)$,

\ind so by theorem~3.46(i) and theorem~3.48(i) $+(\v+\w,\u) =
+((\v,\u) + (\w,\u)) = (+(\v,\u)) + (+(\w,\u))$,

\ind i.e., $M^{B+C}_A = M^B_A + M^C_A$.

This shows that $\forall A,B,C\ M^{B+C}_A = M^B_A + M^C_A$.

\medbreak

(v) follows from part~(iv) by induction.

\medbreak

(vi)

Consider any positive line segments $A,B,C$.

\ind Choose a vector $\u$ such that $\mod\u \cong A$,

\ind and by theorem~5.29(iii) choose the vectors $\v,\w$ such that $\v,\w
\isosense \u$ and $\mod\v \cong B$ and $\mod\w \cong C$.

\ind Then $\v \isosense \w$, so by theorem~3.40(ii) $(\w,\v) \times
(\v,\u) = (\w,\u)$,

\ind so
$$\eqqalign\quad{
M^C_B M^B_A
&\equiv +(\w,\v) \times +(\v,\u)
= +((\w,\v) \times (\v,\u)) &\text{by theorem~3.48(iii)} \cr
&= +(\w,\u) &\text{by theorem~3.46(i)} \cr
&\equiv M^C_A. &\cr
}$$

This shows that $\forall A,B,C\ M^C_B M^B_A = M^C_A$.

\medbreak

(vii)

Consider any positive line segments $A,B$.

\ind By parts~(vi,ii) $M^A_B M^B_A = M^A_A = 1$,

\ind so $M^B_A = (M^A_B)\inv$.

This shows that $\forall A,B\ M^B_A = (M^A_B)\inv$. \qed }

\theorem 5.44.

\item{(i)} $\forall\u,\v,\x,\y\ \bigl( \propB\u\v\x\y \iff ((\u \isosense \v
\and \x \isosense \y) \OR (-\u \isosense \v \and -\x \isosense \y)) \and
M^{\mod\u}_{\mod\v} = M^{\mod\x}_{\mod\y} \bigr)$

\item{(ii)} $\forall\u,\v,\x,\y\ (\u \isosense \v \and \x \isosense \y \imp
((\u,\v) < (\x,\y) \iff M^{\mod\u}_{\mod\v} < M^{\mod\x}_{\mod\y}))$ \quad
(using the ordering on vector ratios)

\indentedlayout{

\proof

(i)

Consider any vectors $\u,\v,\x,\y$.

\ind Suppose $\propB\u\v\x\y$.

\iind Then by theorem~3.35(ii) $\u \propto \v$,

\iind so by theorem~3.32(viii) $\u \isosense \v \OR -\u \isosense \v$.

\iind Suppose $\u \isosense \v$.

\iiind Then by theorem~3.35(v) $\x \isosense \y$,

\iiind so $(\u,\v) = (\x,\y)$,

\iiind so by theorem~3.46(i) $M^{\mod\u}_{\mod\v} \equiv +(\u,\v) = +(\x,\y)
\equiv M^{\mod\x}_{\mod\y}$.

\iind This shows that $\u \isosense \v \imp \x \isosense \y \and
M^{\mod\u}_{\mod\v} = M^{\mod\x}_{\mod\y}$.

\iind Suppose $-\u \isosense \v$.

\iiind By theorem~3.36(v) $\propB{(-\u)}\v{(-\x)}\y$,

\iiind so by theorem~3.35(v) $-\x \isosense \y$,

\iiind so $(-\u,\v) = (-\x,\y)$,

\iiind so by theorem~3.46(i) and theorem~5.43(iii) $M^{\mod\u}_{\mod\v}
= M^{\mod{-\u}}_{\mod\v} \equiv +(-\u,\v) = +(-\x,\y) \equiv
M^{\mod{-\x}}_{\mod\y} = M^{\mod\x}_{\mod\y}$.

\iind This shows that $-\u \isosense \v \imp -\x \isosense \y \and
M^{\mod\u}_{\mod\v} = M^{\mod\x}_{\mod\y}$.

\iind Thus in both cases $M^{\mod\u}_{\mod\v} = M^{\mod\x}_{\mod\y}$,

\iind and also $(\u \isosense \v \and \x \isosense \y) \OR (-\u \isosense \v
\and -\x \isosense \y)$.

\ind This shows that $\propB\u\v\x\y \imp ((\u \isosense \v \and \x \isosense
\y) \OR (-\u \isosense \v \and -\x \isosense \y)) \and
M^{\mod\u}_{\mod\v} = M^{\mod\x}_{\mod\y}$.

\ind Conversely suppose $(\u \isosense \v \and \x \isosense \y) \OR (-\u
\isosense \v \and -\x \isosense \y)$ and $M^{\mod\u}_{\mod\v} =
M^{\mod\x}_{\mod\y}$.

\iind Suppose $\u \isosense \v$ and $\x \isosense \y$.

\iiind Then $+(\u,\v) \equiv M^{\mod\u}_{\mod\v} = M^{\mod\x}_{\mod\y}
\equiv +(\x,\y)$,

\iiind so by theorem~3.46(i) $(\u,\v) = (\x,\y)$,

\iiind i.e., $\propB\u\v\x\y$.

\iind This shows that $\u \isosense \v \and \x \isosense \y \imp
\propB\u\v\x\y$.

\iind Suppose $-\u \isosense \v$ and $-\x \isosense \y$.

\iiind By theorem~5.43(iii) $+(-\u,\v) \equiv M^{\mod{-\u}}_{\mod\v} =
M^{\mod\u}_{\mod\v} = M^{\mod\x}_{\mod\y} = M^{\mod{-\x}}_{\mod\y} \equiv
+(-\x,\y)$,

\iiind so by theorem~3.46(i) $(-\u,\v) = (-\x,\y)$,

\iiind i.e., $\propB{(-\u)}\v{(-\x)}\y$,

\iiind so by theorem~3.36(v) $\propB\u\v\x\y$.

\iind This shows that $-\u \isosense \v \and -\x \isosense \y \imp
\propB\u\v\x\y$.

\iind Thus in both cases $\propB\u\v\x\y$.

\ind This shows that $((\u \isosense \v \and \x \isosense \y) \OR (-\u
\isosense \v \and -\x \isosense \y)) \and M^{\mod\u}_{\mod\v} =
M^{\mod\x}_{\mod\y} \imp \propB\u\v\x\y$.

\ind Thus $\propB\u\v\x\y \iff ((\u \isosense \v \and \x \isosense \y) \OR (-\u
\isosense \v \and -\x \isosense \y)) \and M^{\mod\u}_{\mod\v} =
M^{\mod\x}_{\mod\y}$.

This proves part~(i).

\medbreak

(ii)

Consider any vectors $\u,\v,\x,\y$ such that $\u \isosense \v$ and $\x \isosense
\y$.

\ind Then
$$\eqqalign\quad{
(\u,\v) < (\x,\y)
&\iff +(\u,\v) < +(\x,\y) &\text{by theorem~3.46(i)} \cr
&\iff M^{\mod\u}_{\mod\v} < M^{\mod\x}_{\mod\y}. &\cr
}$$

This shows that $\forall\u,\v,\x,\y\ (\u \isosense \v \and \x \isosense \y \imp
((\u,\v) < (\x,\y) \iff M^{\mod\u}_{\mod\v} < M^{\mod\x}_{\mod\y}))$. \qed }

\bigbreak\f
The next theorem establishes the relation between the three sorts of algebraic
structure defined on lines so far: the coordinate function $f:points(l) \to
\DVR$ defined in Euclidean incidence-order geometry, the ordered abelian group
$\Cal P_{0,1}(l)$ defined in incidence-order-congruence geometry, and the
length-measurement function $M$ defined here in Euclidean
incidence-order-congruence geometry.

\theorem 5.45. Given any line $l$, and separate points $0,1 \from l$,

\item{(i)} $\forall a,b:\Cal P_{0,1}(l)\ \bigl( a < b \imp f(b) - f(a) = M^{\seg
ab}_{\seg 01} \bigr)$,

\item{(ii)} $f:\Cal P_{0,1}(l) \to \DVR$ is an isomorphism of ordered abelian
groups,

\medskip\f
where $f:points(l) \to DVR$ is the coordinate function on $01 = l$, defined in
\S3.7, and $\Cal P_{0,1}(l)$ is the ordered abelian group of points of $l$,
defined in \S4.13.

\indentedlayout{

\proof

Consider any line $l$ and separate points $0,1\from l$.

\ind (i)

\ind Consider any points $a,b\from l$ such that $a < b$ (in the ordering of
$\Cal P_{0,1}(l)$).

\iind This means $\T(0,1,a,b)$,

\iind so by theorem~3.31(xi) $\vec 01 \isosense \vec ab$.

\iind Then by theorem~3.53(iv) $f(b)- f(a) = +(\vec ab,\vec 01) \equiv M^{\seg
ab}_{\seg 01}$.

\ind This shows that $\forall a,b:\Cal P_{0,1}(l)\ \bigl( a < b \imp f(b) - f(a)
= M^{\seg ab}_{\seg 01} \bigr)$.

\medbreak

\ind (ii)

\ind Theorem~3.53(ii) tells us that $f$ is a positive bijection.

\ind Consider any points $a,b:\Cal P_{0,1}(l)$ such that $f(a) < f(b)$.

\iind By theorem~3.54(iv) $\vec ab \isosense \vec 01$,

\iind so by theorem~3.31(xi) $\T(a,b,0,1)$,

\iind so by theorem~2.27(iv) $\T(0,1,a,b)$,

\iind which means $a < b$.

\ind This shows that $\forall a,b:\Cal P_{0,1}(l)\ (f(a) < f(b) \imp a < b)$.

\smallskip

\ind Consider any points $a,b:\Cal P_{0,1}(l)$.

\iind Define the point $c \equiv a+b$.

\iind Recall the definition $a+b \equiv f^b_0(a)$, where $f^b_0$ is the
autometry on $l$ that maps $0$ to $b$.

\iind By theorem~5.29(v) $\vec 0a = \vec{f^b_0(0)}{f^b_0(a)} = \vec bc$,

\iind so by theorem~3.54(i) $f(a)-f(0) = f(c)-f(b)$,

\iind so $f(c) = f(a)+f(b)$.

\ind This shows that $\forall a,b:\Cal P_{0,1}(l)\ f(a+b) = f(a) + f(b)$.

\ind Thus $f$ is an isomorphism of ordered abelian groups.

\smallskip

This proves the theorem. \qed }

\subhead{5.9. Inner products and Pythagoras' theorem}

\defn Define a function $\cos$ mapping angles to real numbers as follows.
Given any angle $\angle bac$, choose the point $d$ given by theorem~4.3(iv) such
that $d \sim_a b$ and $\seg ad \cong \seg ac$, and define the coordinate
function $f$ on the line $ab$ determined by $a$ and $d$. Then
$$ \cos(\angle bac) \equiv f(\pi_{ab}(c)). $$

\theorem 5.46.

\item{(i)} $\forall a,b,c,c'\ (a \apart b \and c \sim_a c' \imp \cos(\angle
bac) = \cos(\angle ba{c'}))$

\item{(ii)} $\forall\angle bac,\angle{b'}{a'}{c'}\ (\cos(\angle bac) >
\cos(\angle{b'}{a'}{c'}) \iff \angle bac \smaller \angle{b'}{a'}{c'})$

\item{(iii)} $\forall\angle bac\ -\!1 \le \cos(\angle bac) \le 1$

\item{(iv)} $\forall\angle bac\ (b \sim_a c \imp \cos(\angle bac) = 1)$

\item{(v)} $\forall\angle bac\ (\angle bac \isright \imp \cos(\angle bac) =
0)$

\item{(vi)} $\forall\angle bac\ (\B(b,a,c) \imp \cos(\angle bac) = -1)$

\item{(vii)} $\forall\angle bac\ \forall c_1\ (\angle bac \acute \and c_1 =
\pi_{ab}(c) \imp \cos(\angle bac) = M^{\seg a{c_1}}_{\seg ac})$

\item{(viii)} $\forall\angle bac\ \forall c_1\ (\angle bac \obtuse \and c_1 =
\pi_{ab}(c) \imp \cos(\angle bac) = -M^{\seg a{c_1}}_{\seg ac})$

\indentedlayout{

\proof

(i)

Consider any points $a,b,c,c'$ such that $a \apart b$ and $c \sim_a c'$.

\ind By theorem~4.3(iv) choose the points $d,d'$ such that $d,d' \sim_a b$ and
$\seg ad \cong \seg ac$ and $\seg a{d'} \cong \seg a{c'}$.

\ind Define the coordinate function $f$ on the line $ab$ determined by $a$
and $d$, and the coordinate function $f'$ on the line $ab$ determined by $a$ and
$d'$.

\ind Define the order relation $<$ on $\Cal P_{a,d}(ab)$ and the order
relation $<'$ on $\Cal P_{a,d'}(ab)$. (The two orderings are in fact equal, but
we shall not need this.)

\ind Define the projections $c_1 \equiv \pi_{ab}(c)$ and $c'_1 \equiv
\pi_{ab}(c')$.

\ind Suppose $c_1 \apart a$.

\iind Then by theorem~4.71(vi) $c_1 \sim_a c'_1$,

\iind so by theorem~5.36 $\propB{\vec ac}{\vec a{c'}}{\vec a{c_1}}{\vec
a{c'_1}}$,

\iind so by theorem~5.44(i) $M^{\seg ac}_{\seg a{c'}} = M^{\seg a{c_1}}_{\seg
a{c'_1}}$,

\iind so by theorem~5.43(iii,vii,vi) $M^{\seg a{c_1}}_{\seg ad}
= M^{\seg a{c_1}}_{\seg ac} = M^{\seg a{c_1}}_{\seg a{c'_1}} M^{\seg
a{c'_1}}_{\seg ac} = M^{\seg ac}_{\seg a{c'}} M^{\seg a{c'_1}}_{\seg ac} =
M^{\seg a{c'_1}}_{\seg a{c'}} = M^{\seg a{c'_1}}_{\seg a{d'}}$.

\iind Now $c_1 \sim_{a,ab} b \OR c_1 \simapart_{a,ab} b$.

\iind Suppose $c_1 \sim_{a,ab} b$.

\iiind Then $c_1 \sim_a b \sim_a d$,

\iiind so $c'_1 \sim_a c_1 \sim_a b \sim_a d'$ also,

\iiind so by theorem~4.109(iii) $a < c_1$ and $a <' c'_1$,

\iiind so by theorem~5.45(i) $f(c_1)-f(a) = M^{\seg a{c_1}}_{\seg ad}$
and $f'(c'_1)-f'(a) = M^{\seg a{c'_1}}_{\seg a{d'}}$,

\iiind so $\cos(\angle bac) \equiv f(c_1) = f(c_1)-f(a) = M^{\seg a{c_1}}_{\seg
ad} = M^{\seg a{c'_1}}_{\seg a{d'}} = f'(c'_1)-f'(a) = f'(c'_1) \equiv
\cos(\angle ba{c'})$.

\iind This shows that $c_1 \sim_{a,ab} b \imp \cos(\angle bac) = \cos(\angle
ba{c'})$.

\iind Suppose $c_1 \simapart_{a,ab} b$.

\iiind Then $c_1 \simapart_{a,ab} b \sim_{a,ab} d$,

\iiind so $\B(c_1,a,d)$.

\iiind Also $c'_1 \sim_{a,ab} c_1 \simapart_{a,ab} b \sim_{a,ab} d'$,

\iiind so $\B(c'_1,a,d')$,

\iiind so by theorem~4.109(ii) $c_1 < a$ and $c'_1 <' a$,

\iiind so by theorem~5.45(i) $f(a)-f(c_1) = M^{\seg a{c_1}}_{\seg ad}$
and $f'(a)-f'(c'_1) = M^{\seg a{c'_1}}_{\seg a{d'}}$,

\iiind so $\cos(\angle bac) \equiv f(c_1) = -(f(a)-f(c_1))
= -M^{\seg a{c_1}}_{\seg ad} = -M^{\seg a{c'_1}}_{\seg a{d'}} =
-(f'(a)-f'(c'_1)) = f'(c'_1) \equiv \cos(\angle ba{c'})$.

\iind This shows that $c_1 \simapart_{a,ab} b \imp \cos(\angle bac) =
\cos(\angle ba{c'})$.

\iind Thus in either case $\cos(\angle bac) = \cos(\angle ba{c'})$.

\ind This shows that $c_1 \apart a \imp \cos(\angle bac) = \cos(\angle ba{c'})$.

\ind Suppose $c_1 = a$.

\iind Then by theorem~4.71(ii) $c'_1 = a$ too,

\iind so $\cos(\angle bac) \equiv f(c_1) = f(a) = 0 = f'(a) = f'(c'_1) =
\cos(\angle ba{c'})$.

\ind This shows that $c_1 = a \imp \cos(\angle bac) = \cos(\angle ba{c'})$.

\ind Thus by theorem~0.1 $\cos(\angle bac) = \cos(\angle ba{c'})$.

This shows that $\forall a,b,c,c'\ (a \apart b \and c \sim_a c' \imp \cos(\angle
bac) = \cos(\angle ba{c'}))$.

\medbreak

(ii)

First we prove it under an additional condition, $\seg ac \cong \seg{a'}{c'}$.

Consider any angles $\angle bac,\angle{b'}{a'}{c'}$ such that $\seg ac \cong
\seg{a'}{c'}$.

\ind By theorem~4.3(iv) choose the points $d,d'$ such that $d \sim_a b$ and
$\seg ad \cong \seg ac$ and $d' \sim_{a'} b'$ and $\seg{a'}{d'} \cong
\seg{a'}{c'} \cong \seg ac$.

\ind Define the coordinate function $f$ on the line $ab$ determined by $a$ and
$d$, and the coordinate function $f'$ on the line $a'b'$ determined by $a'$ and
$d'$.

\ind Define the order relation $<$ on $\Cal P_{a,d}(ab)$ and the order relation
$<'$ on $\Cal P_{a',d'}(a'b')$.

\ind Define the projections $c_1 \equiv \pi_{ab}(c)$ and $c'_1 \equiv
\pi_{a'b'}(c')$.

\ind By theorem~3.25(i) choose the points $e,e'$ such that $\vec ad = \vec de$
and $\vec{a'}{d'} = \vec{d'}{e'}$.

\ind By theorem~3.25(xiii) $e \in ab$ and $e' \in a'b'$,

\ind so by theorem~3.54(i) $f(e)-f(d) = f(d)-f(a) = 1$ and $f'(e')-f'(d') =
f'(d')-f'(a') = 1$,

\ind so $f(e) = 2$ and $f'(e') = 2$,

\ind so by theorem~5.45(ii) $d < e$ and $d' <' e'$.

\ind By axiom~4.2 choose points $d^*,d^\dagger$ such that $\B(d^*,a,d)$ and
$\seg ad \cong \seg a{d^*}$ and $\B(d^\dagger,a',d')$ and $\seg{a'}{d'} \cong
\seg{a'}{d^\dagger}$.

\ind Then by theorem~4.73(i) $c_1 \in \seg{d^*}d$,

\ind and by theorem~4.109(ii) $d^* < a < d$,

\ind so by theorem~4.109(vi) $d^* \le c_1 \le d < e$,

\ind so by theorem~5.45(i) and theorem~5.43(iii,vii)
$2 - f(c_1) = M^{\seg{c_1}e}_{\seg ad} = M^{\seg{c_1}e}_{\seg ac}$,

\ind and similarly $d^\dagger \le' c'_1 \le' d' <' e'$ and $2 - f'(c'_1) =
M^{\seg{c'_1}{e'}}_{\seg{a'}{d'}} = M^{\seg{c'_1}{e'}}_{\seg{a'}{c'}} =
M^{\seg{c'_1}{e'}}_{\seg ac}$.

\ind Also by theorem~4.109(vi) $d \in \seg{c_1}e$ and $d' \in \seg{c'_1}{e'}$,

\ind and by theorem~5.27(iii) $\seg de \cong \seg ad \cong \seg ac \cong
\seg{a'}{c'} \cong \seg{a'}{d'} \cong \seg{d'}{e'}$.

\ind Then
$$\kern-7pt\eqqalign\ {
\cos(\angle bac) > \cos(\angle{b'}{a'}{c'})
&\iff f(c_1) > f'(c'_1) &\cr
&\iff M^{\seg{c_1}e}_{\seg ac} < M^{\seg{c'_1}{e'}}_{\seg ac} &\cr
&\iff \seg{c_1}e \shorter \seg{c'_1}{e'} &\text{by theorem~5.43(iii)} \cr
&\iff \seg{c_1}d \shorter \seg{c'_1}{d'} &\text{by theorem~4.7(i), axiom~4.4}
\cr
&\iff \seg cd \shorter \seg{c'}{d'} &\text{by theorem~4.73(ii)} \cr
&\iff \angle dac \smaller \angle{d'}{a'}{c'} &\text{by
theorem~4.24(i), theorem~4.25(i)} \cr
&\iff \angle bac \smaller \angle{b'}{a'}{c'} &\text{by theorem~2.62(iv). }\cr
}$$

This shows that $\forall\angle bac,\angle{b'}{a'}{c'}\ (\seg ac \cong
\seg{a'}{c'} \imp (\cos(\angle bac) > \cos(\angle{b'}{a'}{c'}) \iff \angle bac
\smaller \angle{b'}{a'}{c'}))$.~$(*)$

Now we prove the general case.

Consider any angles $\angle bac$ and $\angle{b'}{a'}{c'}$.

\ind By theorem~4.3(iv) choose a point $c^*$ such that $c^* \sim_a c$ and
$\seg a{c^*} \cong \seg{a'}{c'}$.

\ind By part~(i), $\cos(\angle bac) = \cos(\angle ba{c^*})$.

\ind By theorem~2.62(iv), $\angle bac = \angle ba{c^*}$.

\ind Hence
$$\eqqalign\ {
\cos(\angle bac) > \cos(\angle{b'}{a'}{c'})
&\iff \cos(\angle ba{c^*}) > \cos(\angle{b'}{a'}{c'}) &\cr
&\iff \angle ba{c^*} \smaller \angle{b'}{a'}{c'} &\text{by $(*)$} \cr
&\iff \angle bac \smaller \angle{b'}{a'}{c'}. &\cr
}$$

This shows that $\forall\angle bac,\angle{b'}{a'}{c'}\ (\cos(\angle bac) >
\cos(\angle{b'}{a'}{c'}) \iff \angle bac \smaller \angle{b'}{a'}{c'})$.

\medbreak

(iii--viii)

Consider any angle $\angle bac$.

\ind Choose the point $d$ such that $d \sim_a b$ and $\seg ad \cong \seg ac$.

\ind Choose the coordinate function $f$ on the line $ab$ determined by $a$ and
$d$.

\ind Define the order relation $<$ on $\Cal P_{a,d}(ab)$.

\ind Define the projection $c_1 \equiv \pi_{ab}(c)$.

\ind By axiom~4.2 choose a point $d^*$ such that $\B(d^*,a,d)$ and $\seg ad
\cong \seg a{d^*}$.

\ind Then $d^* \in ab$ and by theorem~4.109(ii) $d^* < a$,

\ind so by theorem~5.45(i) and theorem~5.43(iii,ii) $f(a)-f(d^*) =
M^{\seg{d^*}a}_{\seg ad} = M^{\seg ad}_{\seg ad} = 1$,

\ind so $f(d^*) = -1$.

\ind By theorem~4.73(i) $c_1 \in \seg{d^*}d$,

\ind so by theorem~4.109(vi) $d^* \le c_1 \le d$,

\ind so by theorem~5.45(ii) $f(d^*) \le f(c_1) \le f(d)$,

\ind i.e., $-\!1 \le \cos(\angle bac) \le 1$. This proves part~(iii).

\ind Suppose $b \sim_a c$.

\iind Then $c \in ab$,

\iind so $d = c = c_1$,

\iind so $\cos(\angle bac) \equiv f(c_1) = f(d) = 1$.

\ind This shows that $b \sim_a c \imp \cos(\angle bac) = 1$. This proves
part~(iv).

\ind Suppose $\angle bac \isright$.

\iind Then $ac \perp_a ab$, so $c_1 = a$,

\iind so $\cos(\angle bac) \equiv f(c_1) = f(a) = 0$.

\ind This shows that $\angle bac \isright \imp \cos(\angle bac) = 0$. This
proves part~(v).

\ind Suppose $\B(b,a,c)$.

\iind Then $c \in ab$,

\iind so $c_1 = c$ and $c \simapart_{a,ab} b \sim_{a,ab} d$,

\iind so $\B(c,a,d)$,

\iind so by theorem~4.109(ii) $c < a$,

\iind so by theorem~5.45(i) and theorem~5.43(iii,ii) $f(a)-f(c) = M^{\seg
ac}_{\seg ad} = M^{\seg ad}_{\seg ad} = 1$,

\iind so $\cos(\angle bac) \equiv f(c_1) = f(c) = -1$.

\ind This shows that $\B(b,a,c) \imp \cos(\angle bac) = -1$. This proves
part~(vi).

\ind By theorem~4.45 choose a line $l$ such that $ab \perp_a l$, and a point
$d' \from l$ such that $a \apart d'$.

\ind Then $\angle ba{d'}$ is right.

\ind Suppose $\angle bac$ is acute.

\iind Then by theorem~4.37(i) $\angle bac \smaller \angle ba{d'}$,

\iind so by parts~(ii,v) $f(c_1) \equiv \cos(\angle bac) > \cos(\angle bad')
= 0 = f(a)$,

\iind so by theorem~5.45(ii) $c_1 > a$,

\iind so by theorem~5.45(i) and theorem~5.43(iii,vii) $f(c_1)-f(a) = M^{\seg
a{c_1}}_{\seg ad} = M^{\seg a{c_1}}_{\seg ac}$,

\iind so $\cos(\angle bac) \equiv f(c_1) = M^{\seg a{c_1}}_{\seg ac}$.

\ind This shows that $\angle bac \acute \imp \cos(\angle bac) = M^{\seg
a{c_1}}_{\seg ac}$, where $c_1 = \pi_{ab}(c)$. This proves part~(vii).

\ind Suppose $\angle bac$ is obtuse.

\iind Then by theorem~4.37(ii) $\angle bac \bigger \angle ba{d'}$,

\iind so by parts~(ii,v) $f(c_1) \equiv \cos(\angle bac) < \cos(\angle bad')
= 0 = f(a)$,

\iind so by theorem~5.45(ii) $c_1 < a$,

\iind so by theorem~5.45(i) and theorem~5.43(iii,vii) $f(a)-f(c_1) = M^{\seg
a{c_1}}_{\seg ad} = M^{\seg a{c_1}}_{\seg ac}$,

\iind so $\cos(\angle bac) \equiv f(c_1) = -M^{\seg a{c_1}}_{\seg ac}$.

\ind This shows that $\angle bac \obtuse \imp
\cos(\angle bac) = -M^{\seg a{c_1}}_{\seg ac}$, where $c_1 =
\pi_{ab}(c)$. This proves part~(viii).

This proves parts~(iii--viii). \qed }

\bigbreak\f
Now choose a positive line segment $U$ as unit of measurement. We shall define
an inner product for vectors (relative to $U$); the first version, $\vec ab \fip
\vec cd$, is defined only in the case where $c \apart d$; the second version,
$\vec ab \cdot \vec cd$, is free of this limitation.

\defn (First version of inner product) For any points $a,b,c,d$ such that $c
\apart d$, define
$$ \vec ab \fip \vec cd \equiv (f(\pi_l(b))-f(\pi_l(a))) \, (M^{\seg cd}_U)^2 $$
where $l \equiv cd$ and $f:points(l)\to\DVR$ is the coordinate function on $l$
determined by $c$ and $d$.

\theorem 5.47.

\item{(i)} $\forall\u,\u'\ \forall \v\!\apart\!\0\ (\u \fip \v \apart
\u' \fip \v \imp \u \apart \u')$

\item{(ii)} $\forall\v\!\apart\!\0\ \, \0 \fip \v = 0$

\item{(iii)} $\forall\u,\u'\ \forall\v\!\apart\!\0\ (\u + \u') \fip
\v = \u \fip \v + \u' \fip \v$

\item{(iv)} $\forall\v\!\apart\!\0\ \v \fip \v = (M^{\mod\v}_U)^2$

\item{(v)} $\forall P\ \forall\v\equiv\vec cd
\apart \0\ (P \perp cd \imp \forall a\from P\ \forall b\ (b \out P \iff
\vec ab \fip \v \apart 0))$

\indentedlayout{

\proof

Consider any vector $\v\equiv\vec cd$ such that $\v \apart \0$.

\ind Then $c \apart d$,

\ind so choose the line $l \equiv cd$,

\ind and construct the coordinate function $f:points(l)\to\DVR$ on $l$
determined by $c,d$.

\medbreak

\ind (i)

\ind Consider any vectors $\u\equiv\vec ab$ and $\u'\equiv\vec{a'}{b'}$ such
that $\u \fip \v \apart \u' \fip \v$.

\iind Then $(f(\pi_l(b))-f(\pi_l(a))) \, (M^{\seg cd}_U)^2 \apart
(f(\pi_l(b'))-f(\pi_l(a'))) \, (M^{\seg cd}_U)^2$,

\iind so $f(\pi_l(b))-f(\pi_l(a)) \apart f(\pi_l(b'))-f(\pi_l(a'))$,

\iind so by theorem~3.54(i) $\vec{\pi_l(a)}{\pi_l(b)} \apart
\vec{\pi_l(a')}{\pi_l(b')}$,

\iind so by theorem~5.30(ii) $\u \apart \u'$.

\ind This shows that $\forall\u,\u'\ (\u \fip \v \apart \u' \fip \v
\imp \u \apart \u')$.

\medbreak

\ind (ii)

\ind $\0 \equiv \vec aa$, for an arbitrary point $a$,

\ind so $\0 \fip \v = (f(\pi_l(a))-f(\pi_l(a))) \, (M^{\seg cd}_U)^2 = 0$.

\medbreak

\ind (iii)

\ind Consider any vectors $\u\equiv\vec ab$ and $\u'\equiv\vec{a'}{b'}$.

\iind Now, $\vec ab + \vec{a'}{b'} \equiv \vec ag$, where $g$ is the point such
that $\vec{a'}{b'} = \vec bg$.

\iind Then by theorem~5.30(i) $\vec{\pi_l(a')}{\pi_l(b')} =
\vec{\pi_l(b)}{\pi_l(g)}$,

\iind so by theorem~3.54(i) $f(\pi_l(b')) - f(\pi_l(a')) = f(\pi_l(g)) -
f(\pi_l(b))$.

\iind Then
$$\eqalign{
(\u + \u') \fip \v
&= (f(\pi_l(g))-f(\pi_l(a))) \, (M^{\seg cd}_U)^2 \cr
&= (f(\pi_l(b))-f(\pi_l(a))) \, (M^{\seg cd}_U)^2 +
(f(\pi_l(g))-f(\pi_l(b))) \, (M^{\seg cd}_U)^2 \cr
&= (f(\pi_l(b))-f(\pi_l(a))) \, (M^{\seg cd}_U)^2 +
(f(\pi_l(b'))-f(\pi_l(a'))) \, (M^{\seg cd}_U)^2 \cr
&= \u \fip \v + \u' \fip \v.
}$$

\ind This shows that $\forall\u,\u'\ (\u + \u') \fip \v = \u \fip \v + \u' \fip
\v$.

\medbreak

\ind (iv)

\ind We have $\v \fip \v
= (f(\pi_l(d))-f(\pi_l(c))) \, (M^{\seg cd}_U)^2 = (f(d)-f(c)) \, (M^{\seg
cd}_U)^2 = (1-0) \, (M^{\seg cd}_U)^2 = (M^{\mod\v}_U)^2$.

\medbreak

\ind (v)

\ind Consider any plane $P$ such that $P \perp l$, and any points $a\from P$ and
$b$.

\iind Then $\vec ab \fip \v = (f(\pi_l(b))-f(\pi_l(a))) \, (M^{\seg cd}_U)^2$,

\iind so by theorem~4.70(iii) $\vec ab \fip \v \apart 0 \iff
f(\pi_l(b))-f(\pi_l(a)) \apart 0 \iff \pi_l(b) \apart \pi_l(a) \iff b \out P$.

\ind This shows that $\forall P\ (P \perp cd \imp \forall a\from P\ \forall b\
(b \out P \iff \vec ab \fip \v \apart 0))$.

This proves the theorem. \qed }

\theorem 5.48. $\forall\u,\v,\v'\ (\v,\v' \apart \0 \and \v = \v' \imp
\u \fip \v = \u \fip \v')$

\indentedlayout{

\proof

Consider any vectors $\v\equiv\vec cd$ and $\v'\equiv\vec{c'}{d'}$, where
$\v,\v' \apart \0$ and $\v = \v'$.

\ind Then $c \apart d$ and $c' \apart d'$,

\ind and by theorem~5.27(iii) $\seg cd \cong \seg{c'}{d'}$,

\ind so by theorem~5.43(iii) $M^{\seg cd}_U = M^{\seg{c'}{d'}}_U$.

\ind Define the lines $l \equiv cd$ and $l' \equiv c'd'$.

\ind By theorem~3.25(x) $\vec cd =_2 \vec{c'}{d'}$,

\ind so by theorem~3.24(vii) $l \preparallel l'$.

\ind Construct the coordinate function $f:points(l)\to\DVR$ on $l$ determined by
$c,d$

\ind and the coordinate function $f':points(l')\to\DVR$ on $l'$ determined by
$c',d'$.

\ind Consider any points $a,b$ such that $\pi_l(a) \apart \pi_l(b)$.

\iind By theorem~4.64(i) choose the plane $P$ such that $a \in P$ and $P \perp
l$,

\iind and the plane $Q$ such that $b \in Q$ and $Q \perp l$.

\iind Then by theorem~5.9(i) $P \perp l'$ and $Q \perp l'$,

\iind and by theorem~5.8(i) $P \preparallel Q$.

\iind By theorem~4.49(i) $l \liesout P$.

\iind Choose the points $a_1,b_1,a'_1,b'_1$ such that $P \perp_{a_1} l$ and $Q
\perp_{b_1} l$ and $P \perp_{a'_1} l'$ and $Q \perp_{b'_1} l'$.

\iind Thus $a_1=\pi_l(a)$ and $b_1=\pi_l(b)$ and
$a'_1=\pi_{l'}(a)$ and $b'_1=\pi_{l'}(b)$.

\iind By theorem~3.25(xviii) $\vec{a_1}{a'_1} = \vec{b_1}{b'_1}$,

\iind so by theorem~3.27(viii) $\vec{a_1}{b_1} = \vec{a'_1}{b'_1}$.

\iind Since $a_1b_1 = l = cd$ we have $\vec{a_1}{b_1} \propto \vec cd$,

\iind so by theorem~3.35(ix) $\propB{\vec{a_1}{b_1}}{\vec
cd}{\vec{a_1}{b_1}}{\vec cd}$,

\iind i.e., $\propB{\vec{a_1}{b_1}}{\vec cd}{\vec{a'_1}{b'_1}}{\vec{c'}{d'}}$,

\iind so by theorem~3.55 $(f(b_1)-f(a_1))(f(d)-f(c))\inv =
(f'(b'_1)-f'(a'_1))(f'(d')-f'(c'))\inv$,

\iind i.e., $f(b_1)-f(a_1) = f'(b'_1)-f'(a'_1)$.

\ind This shows that $\forall a,b\ (\pi_l(a) \apart
\pi_l(b) \imp f(\pi_l(b))-f(\pi_l(a)) = f'(\pi_{l'}(b))-f'(\pi_{l'}(a)))$.

\ind Now consider any vector $\u\equiv\vec ab$.

\iind Choose a point $e\from l$ such that $e \apart \pi_l(a),\pi_l(b)$.

\iind Then $\pi_l(e) \apart \pi_l(a),\pi_l(b)$,

\iind so, by what has just been proved,
$f(\pi_l(e))-f(\pi_l(a)) = f'(\pi_{l'}(e))-f'(\pi_{l'}(a))$ and
$f(\pi_l(b))-f(\pi_l(e)) = f'(\pi_{l'}(b))-f'(\pi_{l'}(e))$,

\iind so $f(\pi_l(b))-f(\pi_l(a)) = f'(\pi_{l'}(b))-f'(\pi_{l'}(a))$,

\iind so $\u \fip \v = (f(\pi_l(b))-f(\pi_l(a))) (M^{\seg cd}_U)^2
= (f'(\pi_{l'}(b))-f'(\pi_{l'}(a))) (M^{\seg{c'}{d'}}_U)^2 = \u \fip \v'$.

\ind This shows that $\forall\u\ \u \fip \v = \u \fip \v'$.

This shows that $\forall\u,\v,\v'\ (\v,\v' \apart \0 \and \v = \v' \imp \u \fip
\v = \u \fip \v')$. \qed }

\theorem 5.49.

\item{(i)} $\forall a,b,c\ (a \apart b,c \imp \vec ac \fip \vec ab = M^{\seg
ac}_U M^{\seg ab}_U \cos(\angle bac))$

\item{(ii)} $\forall\u,\v\!\apart\!\0\ \v \fip \u = \u \fip \v$

\indentedlayout{

\proof

(i)

Consider any points $a,b,c$ such that $a \apart b,c$.

\ind Define the line $l \equiv ab$ and the coordinate function $f$ on $l$
determined by $a$ and $b$.

\ind By theorem~4.3(iv) choose the point $d$ such that $d \sim_a b$ and
$\seg ad \cong \seg ac$.

\ind Define the coordinate function $f'$ on $l$ determined by $a$ and $d$.

\ind By theorem~3.56 choose $\alpha,\beta:DVR$ such that $\forall c\from l\
f'(c) = \alpha + f(c)\beta$.

\ind We have $f'(a) = 0 = f(a)$, so $\alpha = 0$.

\ind Define the order relation $<'$ on $\Cal P_{a',d'}(l)$.

\ind Since $d \sim_a b$ theorem~4.109(iii) gives $a <' b$,

\ind so by theorem~5.45(i) $f'(b)-f'(a) = M^{\seg ab}_{\seg ad}$,

\ind but $f'(b)-f'(a) = (f(b)-f(a))\beta = \beta$,

\ind so $\beta = M^{\seg ab}_{\seg ad}$.

\ind Then
$$\eqqalign\quad{
ac \fip ab &\equiv (f(\pi_l(c))-f(\pi_l(a))) (M^{\seg ab}_U)^2 &\cr
&= f(\pi_l(c)) (M^{\seg ab}_U)^2 &\cr
&= f(\pi_l(c)) M^{\seg ab}_{\seg ad} M^{\seg ad}_U M^{\seg ab}_U
&\text{by theorem~5.43(vi)}\cr
&= f(\pi_l(c)) \beta M^{\seg ad}_U M^{\seg ab}_U &\cr
&= f'(\pi_l(c)) M^{\seg ad}_U M^{\seg ab}_U &\cr
&= f'(\pi_l(c)) M^{\seg ac}_U M^{\seg ab}_U &\text{by theorem~5.43(iii)}\cr
&= M^{\seg ac}_U M^{\seg ab}_U \cos(\angle bac). &\cr
}$$

This shows that $\forall a,b,c\ (a \apart b,c \imp \vec ac \fip \vec ab =
M^{\seg ac}_U M^{\seg ab}_U \cos(\angle bac))$.

\medbreak

(ii)

Consider any vectors $\u,\v\apart\0$.

\ind Then $\u \equiv \vec ab$, for some points $a,b$.

\ind By theorem~3.25(i) choose the point $c$ such that $\v = \vec ac$.

\ind Then $a \apart b,c$,

\ind and by theorem~4.19(i) $\angle bac \cong \angle cab$,

\ind so
$$\eqqalign\quad{
\v \fip \u
&= \vec ac \fip \vec ab &\text{by theorem~5.47(i)} \cr
&= M^{\seg ac}_U M^{\seg ab}_U \cos(\angle bac) &\text{by part~(i)} \cr
&= M^{\seg ab}_U M^{\seg ac}_U \cos(\angle cab) &\text{by theorem~5.46(ii)} \cr
&= \vec ab \fip \vec ac &\text{by part~(i)} \cr
&= \u \fip \v &\text{by theorem~5.48.} \cr
}$$

This shows that $\forall\u,\v\!\apart\!\0\ \v \fip \u = \u \fip \v$. \qed }

\defn (Inner product) For any points $a,b,c,d$, define
$$ \vec ab \cdot \vec cd \equiv \vec ab \fip \vec ce + \vec ab \fip \vec ed $$
for an arbitrary point $e$ such that $c,d \apart e$.

\theorem 5.50.

\item{(i)} The definition of inner product is independent of the choice of
$e$, up to equality.

\item{(ii)} $\forall\u,\u',\v\ (\u \cdot \v \apart \u' \cdot \v \imp \u \apart
\u')$

\item{(iii)} $\forall\v\ \0 \cdot \v = 0$

\item{(iv)} $\forall\u,\u',\v\ (\u + \u') \cdot \v = \u \cdot \v + \u' \cdot \v$

\item{(v)} $\forall\u,\v\ (-\u) \cdot \v = - \u \cdot \v$

\item{(vi)} $\forall\u,\v\ \u \cdot \v = \v \cdot \u$

\indentedlayout{

\proof

(i)

Consider any vectors $\u$ and $\v\equiv\vec cd$.

\ind Consider any points $e,e'$ such that $c,d \apart e,e'$.

\iind Consider any separate points $a,b$.

\iiind Then, using theorem~3.27(i) and theorem~5.47(i,iii) tacitly,
$$\kern-15pt\eqqalign{\hskip-40pt}{
\vec ab \fip \vec ce + \vec ab \fip \vec ed
&= \vec ce \fip \vec ab + \vec ed \fip \vec ab
&\text{by theorem~5.49(ii)}\cr
&= (\vec c{e'} + \vec{e'}e) \fip \vec ab + (\vec e{e'} + \vec{e'}d) \fip \vec ab
&\cr
&= \vec c{e'} \fip \vec ab + \vec{e'}e \fip \vec ab + \vec e{e'} \fip \vec ab
+ \vec{e'}d \fip \vec ab
&\cr
&= \vec c{e'} \fip \vec ab + ( \vec{e'}e + \vec e{e'}) \fip \vec ab
+ \vec{e'}d \fip \vec ab
&\cr
&= \vec c{e'} \fip \vec ab + \vec{e'}{e'} \fip \vec ab + \vec{e'}d \fip \vec ab
&\cr
&= \vec c{e'} \fip \vec ab + 0 + \vec{e'}d \fip \vec ab
&\text{by theorem~5.47(ii)}\cr
&= \vec ab \fip \vec c{e'} + \vec ab \fip \vec{e'}d
&\text{by theorem~5.49(ii).}\cr
}$$

\iind This shows that $\forall^\# a,b\ \vec ab \fip \vec ce + \vec ab \fip \vec
ed = \vec ab \fip \vec c{e'} + \vec ab \fip \vec{e'}d$.

\iind Now $\u\equiv\vec ab$, for some points $a,b$.

\iind Choose a point $f$ such that $f \apart a,b$.

\iind Then, by what has just been proved,
$\vec af \fip \vec ce + \vec af \fip \vec ed = \vec af \fip \vec c{e'} + \vec af
\fip \vec{e'}d$ and $\vec fb \fip \vec ce + \vec fb \fip \vec ed = \vec fb \fip
\vec c{e'} + \vec fb \fip \vec{e'}d$,

\iind so $\vec ab \fip \vec ce + \vec ab \fip \vec ed
= \vec ab \fip \vec c{e'} + \vec ab \fip \vec{e'}d$.

\ind This shows that $\u \cdot \v$ is independent of the choice of $e$, up to
equality.

This proves part~(i).

\medbreak

(ii)

Consider any vectors $\u,\u'$ and $\v\equiv\vec cd$ such that $\u \cdot \v
\apart \u' \cdot \v$.

\ind Choose a point $e \apart c,d$.

\ind Then by part~(i) $\u \fip \vec ce + \u \fip \vec ed = \u \cdot \v \apart
\u' \cdot \v = \u' \fip \vec ce + \u' \fip
\vec ed$,

\ind so by theorem~3.27(vii) $\u \fip \vec ce \apart \u' \fip \vec ce \OR \u
\fip \vec ed \apart \u' \fip \vec ed$,

\ind so by theorem~5.47(i) $\u \apart \u'$.

This shows that $\forall\u,\u',\v\ (\u \cdot \v \apart \u' \cdot \v \imp \u
\apart \u')$.

\medbreak

(iii)

Consider any vector $\v\equiv\vec cd$.

\ind Choose a point $e \apart c,d$.

\ind Then
$$\eqqalign\quad{
\0 \cdot \vec cd
&= \0 \fip \vec ce + \0 \fip \vec ed &\cr
&= 0 + 0 &\text{by theorem~5.47(ii)}\cr
&= 0. &\cr
}$$

This shows that $\forall\v\ \0 \cdot \v = 0$.

\medbreak

(iv)

Consider any vectors $\u,\u'$ and $\v\equiv\vec cd$.

\ind Choose a point $e \apart c,d$.

\ind Then
$$\hskip-8pt\eqqalign\ {
(\u + \u') \cdot \vec cd
&= (\u + \u') \fip \vec ce + (\u + \u') \fip \vec ed &\cr
&= \u \fip \vec ce + \u' \fip \vec ce + \u \fip \vec ed + \u' \fip \vec ed
&\text{by theorem~5.47(iii)}\cr
&= \u \cdot \vec cd + \u' \cdot \vec cd. &\cr
}$$

This shows that $\forall\u,\u',\v\ (\u + \u') \cdot \v = \u \cdot \v + \u' \cdot
\v$.

\medbreak

(v)

Consider any vectors $\u\equiv\vec ab$ and $\v$.

\ind Then
$$\eqqalign\quad{
\vec ab \cdot \v + \vec ba \cdot \v
&= (\vec ab + \vec ba) \cdot \v &\text{by part~(iv)}\cr
&= \vec aa \cdot \v &\text{by theorem~3.27(i) and part~(ii)}\cr
&= 0 &\text{by part~(iii),}\cr
}$$

\ind so $\vec ba \cdot \v = - \vec ab \cdot \v$.

This shows that $\forall\u,\v\ (-\u) \cdot \v = - \u \cdot \v$.

\medbreak

(vi)

Consider any vectors $\u\equiv\vec ab$ and $\v\equiv\vec cd$.

\ind Choose a point $e \apart a,b$ and a point $f \apart c,d$.

\ind Then
$$\eqqalign\ {
&\vec ab \cdot \vec cd &\cr
&= \vec ab \fip \vec cf + \vec ab \fip \vec fd &\cr
&= (\vec ae + \vec eb) \fip \vec cf + (\vec ae + \vec eb) \fip \vec fd
&\text{by theorem~3.27(i), theorem~5.47(i)}\cr
&= \vec ae \fip \vec cf + \vec eb \fip \vec cf + \vec ae \fip \vec fd + \vec eb
\fip \vec fd
&\text{by theorem~5.47(iii)}\cr
&= \vec cf \fip \vec ae + \vec cf \fip \vec eb + \vec fd \fip \vec ae
+ \vec fd \fip \vec eb
&\text{by theorem~5.49}\cr
&= (\vec cf + \vec fd) \fip \vec ae + (\vec cf + \vec fd) \fip \vec eb
&\text{by theorem~5.47(iii)}\cr
&= \vec cd \fip \vec ae + \vec cd \fip \vec eb
&\text{by theorem~3.27(i), theorem~5.47(i)}\cr
&= \vec cd \cdot \vec ab.
&\cr
}$$

This shows that $\forall\u,\v\ \u \cdot \v = \v \cdot \u$. \qed }

\theorem 5.51. $\forall\u\ \forall\v\!\apart\!\0\ \u \cdot \v = \u \fip \v$

\indentedlayout{

\proof

Consider any vectors $\u\equiv\vec ab$ and $\v\apart\0$.

\ind Choose a point $e \apart a,b$.

\ind Then
$$\eqqalign\quad{
\vec ab \cdot \v
&= \v \cdot \vec ab &\text{by theorem~5.50(vi)}\cr
&= \v \fip \vec ae + \v \fip \vec eb &\cr
&= \vec ae \fip \v + \vec eb \fip \v &\text{by theorem~5.49}\cr
&= (\vec ae + \vec eb) \fip \v &\text{by theorem~5.47(iii)}\cr
&= \vec ab \fip \v &\text{by theorem~3.27(i) and theorem~5.47(i).}\cr
}$$

This shows that $\forall\u\ \forall\v\!\apart\!\0\ \u \cdot \v = \u \fip \v$.
\qed }

\theorem 5.52.

\item{(i)} $\forall\v\!\apart\!\0\ \, \v \cdot \v = (M^{\mod\v}_U)^2$

\item{(ii)} $\forall\v\ (\v \cdot \v > 0 \iff \v \apart \0)$

\item{(iii)} $\forall\v\ \v \cdot \v \ge 0$

\indentedlayout{

\proof

(i)

Consider any vector $\v\apart\0$.

\ind By theorem~5.51 and theorem~5.47(iv), $\v \cdot \v = \v
\fip \v = (M^{\mod\v}_U)^2$.

This shows that $\forall\v\!\apart\!\0\ \, \v \cdot \v = (M^{\mod\v}_U)^2$.

\medbreak

(ii)

Consider any vector $\v\equiv\vec ab$.

\ind Suppose $\v \cdot \v > 0$.

\iind Then by theorem~5.50(iii) $\v \cdot \v > 0 = \0 \cdot \v$,

\iind so by theorem~5.50(ii) $\v \apart \0$.

\ind This shows that $\v \cdot \v > 0 \imp \v \apart \0$.

\ind Conversely suppose $\v \apart \0$.

\iind Then by part~(i) $\v \cdot \v = (M^{\mod\v}_U)^2 > 0$.

\ind This shows that $\v \apart \0 \imp \v \cdot \v > 0$.

This shows that $\forall\v\ (\v \cdot \v > 0 \iff \v \apart \0)$.

\medbreak

(iii)

Consider any vector $\v$ such that $\v \cdot \v < 0$.

\ind By part~(ii) $\v = \0$,

\ind so by theorem~5.50(ii,iii) $\v \cdot \v = \0 \cdot \v = 0$,

\ind which contradicts the hypothesis.

This shows that $\forall\v\ \v \cdot \v \ge 0$. \qed }

\theorem 5.53.

\item{(i)} $\forall P\ \forall l\ (P \perp l \imp \forall a,b\from P\ \forall
c,d\from l\ \vec ab \cdot \vec cd = 0)$

\item{(ii)} $\forall l,m\ (l \perp m \imp \forall a,b\from l\ \forall c,d\from
m\ \vec ab \cdot \vec cd = 0)$

\item{(iii)} $\forall P\ \forall^\#c,d\ (P \perp cd \imp \forall a\from P\
\forall b\ (b \out P \iff \vec ab \cdot \vec cd \apart 0))$

\item{(iv)} $\forall P\ \forall l\liesin P\ \forall^\#c,d\from P\ (l \perp cd
\imp \forall a\from l\ \forall b\from P\ (b \out l \iff \vec ab \cdot \vec cd
\apart 0))$

\indentedlayout{

\proof

(i)

Consider any plane $P$ and any line $l$ such that $P \perp l$, and any points
$a,b\from P$ and $c,d \from l$.

\ind Choose a point $e\from l$ such that $c,d \apart e$.

\ind By theorem~5.47(v) $\vec ab \fip \vec ce = 0$ and $\vec ab \fip \vec ed =
0$,

\ind so $\vec ab \cdot \vec cd = \vec ab \fip \vec ce + \vec ab \fip \vec
ed = 0$.

This shows that $\forall P\ \forall l\ (P \perp l \imp \forall a,b\from P\
\forall c,d\from l\ \vec ab \cdot \vec cd = 0)$.

\medbreak

(ii)

Consider any lines $l,m$ such that $l \perp m$, and any points $a,b\from l$ and
$c,d \from m$.

\ind Choose the point $e$ such that $l \perp_e m$.

\ind By theorem~4.50(ii) choose the plane $P$ such that $P \perp_e m$.

\ind Since $e \in P,l$ and $P,l \perp m$, theorem~4.55(i) gives $l \liesin
P$,

\ind so $a,b \in P$,

\ind so by part~(i) $\vec ab \cdot \vec cd = 0$.

This shows that $\forall l,m\ (l \perp m \imp \forall a,b\from l\ \forall
c,d\from m\ \vec ab \cdot \vec cd = 0)$.

\medbreak

(iii)

By theorem~5.51 this is equivalent to theorem~5.47(v).

\medbreak

(iv)

Consider any plane $P$, any line $l \liesin P$, and any separate points
$c,d\from P$ such that $l \perp cd$, and any points $a \from l$ and $b\from P$.

\ind Then $cd \liesin P$.

\ind By theorem~4.58 choose the plane $Q$ such that $P \perp_l Q$.

\ind Then by theorem~4.57(iv) $Q \perp cd$;

\ind also $P \meets_l Q$ and $a \in l \liesin Q$;

\ind so by part~(iii) $b \out l \iff b \out Q \iff \vec ab \cdot \vec cd
\apart 0$.

This shows that $\forall P\ \forall l\liesin P\ \forall^\#c,d\from P\ (l \perp
cd \imp \forall a\from l\ \forall b\from P\ (b \out l \iff \vec ab \cdot \vec cd
\apart 0))$. \qed }

\theorem 5.54. (Orthocentre of a triangle)
$\forall^\text{cl} a,b,c\ \exists! a^*,b^*,c^*,d\ (aa^* \perp_{a^*} bc \and bb^*
\perp_{b^*} ca \and cc^* \perp_{c^*} ab \and \,\apart\!(aa^*,bb^*,cc^*) \and d
\in aa^*,bb^*,cc^*)$

\indentedlayout{

\proof

Consider any contralinear points $a,b,c$.

\ind Since $a \out bc$ use theorem~4.42 to choose the point $a^*$ such that
$aa^* \perp_{a^*} bc$.

\ind Similarly choose the points $b^*,c^*$ such that $bb^* \perp_{b^*} ca$ and
$cc^* \perp_{c^*} ab$.

\ind Then $a \apart a^*$ and $b \apart b^*$ and $c \apart c^*$,

\ind and $a^* \in bc \liesin abc$ and $b^* \in ca \liesin abc$ and $c^* \in ab
\liesin abc$.

\ind Since $aa^* \perp bc \meets_c ca \perp bb^*$ theorem~5.10 gives $aa^*
\meets bb^*$.

\ind Similarly $bb^* \meets cc^*$ and $cc^* \meets aa^*$, so
$\apart\!(aa^*,bb^*,cc^*)$,

\ind Choose the point $d$ such that $aa^* \meets_d bb^*$.

\ind Since $aa^* \perp bc$ theorem~5.53(ii) gives $0 = \vec da \cdot \vec bc =
(\vec dc + \vec ca) \cdot \vec bc$.

\ind Since $bb^* \perp ca$ theorem~5.53(ii) gives $0 = \vec db \cdot \vec ca =
(\vec dc - \vec bc) \cdot \vec ca$.

\ind Adding gives $0
= (\vec dc + \vec ca) \cdot \vec bc + (\vec dc - \vec bc) \cdot \vec ca = \vec
dc \cdot (\vec bc + \vec ca) = \vec dc \cdot \vec ba$,

\ind so since $cc^* \perp ba$ theorem~5.53(iv) gives $d \in cc^*$.

\ind Thus $\exists a^*,b^*,c^*,d\ (aa^* \perp_{a^*} bc \and bb^* \perp_{b^*} ca
\and cc^* \perp_{c^*} ab \and \,\apart\!(aa^*,bb^*,cc^*) \and d \in
aa^*,bb^*,cc^*)$.

\ind For uniqueness consider any points $a^\dagger,b^\dagger,c^\dagger,d'$ such
that $aa^\dagger \perp_{a^\dagger} bc$ and $bb^\dagger \perp_{b^\dagger} ca$ and
$cc^\dagger \perp_{c^\dagger} ab$ and
$\apart\!(aa^\dagger,bb^\dagger,cc^\dagger)$ and $d' \in
aa^\dagger,bb^\dagger,cc^\dagger$.

\iind By theorem~4.42 $a^\dagger = a^*$ and $b^\dagger = b^*$ and $c^\dagger =
c^*$,

\iind so $d' \in aa^*,bb^*$, so $d' = d$.

\ind This shows that $\forall a^\dagger,b^\dagger,c^\dagger,d'\ (
aa^\dagger \perp_{a^\dagger} bc \and bb^\dagger \perp_{b^\dagger} ca \and
cc^\dagger \perp_{c^\dagger} ab \and
\!\apart\!(aa^\dagger,bb^\dagger,cc^\dagger) \and d' \in
aa^\dagger,bb^\dagger,cc^\dagger \imp a^\dagger = a^* \and b^\dagger = b^* \and
c^\dagger = c^* \and d' = d)$.

This shows that $\forall^\text{cl} a,b,c\ \exists!a^*,b^*,c^*,d\ (aa^*
\perp_{a^*} bc \and bb^* \perp_{b^*} ca \and cc^* \perp_{c^*} ab \and
\,\apart\!(aa^*,bb^*,cc^*) \and d \in aa^*,bb^*,cc^*)$. \qed }

\theorem 5.55. (Pythagoras) $\forall^\#a,b,c\ (\angle abc \isright \imp
(M^{\seg ac}_U)^2 = (M^{\seg ab}_U)^2 + (M^{\seg bc}_U)^2)$

\indentedlayout{

\proof

Consider any separate points $a,b,c$ such that $\angle abc$ is right.

\ind Then $\vec ab, \vec ac, \vec bc \apart \0$ and $ab \perp_b bc$,

\ind so by theorem~5.53(ii) $\vec ba \cdot \vec bc = 0$,

\ind so by theorem~5.50(vi,v) $\vec bc \cdot \vec ab = \vec ab \cdot \vec bc =
-\vec ba \cdot \vec bc = 0$,

\ind so
$$\hskip-20pt\eqqalign{}{
(M^{\seg ac}_U)^2 &= \vec ac \cdot \vec ac &\text{by theorem~5.52(i)}\cr
&= (\vec ab + \vec bc) \cdot (\vec ab + \vec bc)
&\text{by theorem~3.27(i), theorem~5.50(ii,vi)}\cr
&= \vec ab \cdot \vec ab + \vec ab \cdot \vec bc + \vec bc \cdot \vec ab +
\vec bc \cdot \vec bc &\text{by theorem~5.50(iv,vi)}\cr
&= \vec ab \cdot \vec ab + \vec bc \cdot \vec bc &\cr
&= (M^{\seg ab}_U)^2 + (M^{\seg bc}_U)^2 &\text{by theorem~5.52(i).}\cr
}$$

This shows that $\forall^\#a,b,c\ (\angle abc \isright \imp (M^{\seg ac}_U)^2 =
(M^{\seg ab}_U)^2 + (M^{\seg bc}_U)^2)$. \qed }

\theorem 5.56. $\forall\u,\v\ (\mod\u \shorter \mod\v \iff \u \cdot \u < \v
\cdot \v)$

\indentedlayout{

\proof

Consider any vectors $\u \equiv \vec ab$ and $\v \equiv \vec cd$.

\ind Suppose $\mod\u \shorter \mod\v$.

\iind By theorem~4.4(i) (positive line segments) $c \apart d$, i.e., $\v \apart
\0$,

\iind so by theorem~5.52(ii) $0 < \v \cdot \v$,

\iind so $0 < \u \cdot \u \OR \u \cdot \u < \v \cdot \v$.

\iind Suppose $0 < \u \cdot \u$.

\iiind Then by theorem~5.52(ii) $\u \apart \0$,

\iiind so by theorem~5.52(i) and theorem~5.43(iii) $\u \cdot \u =
(M^{\mod\u}_U)^2 < (M^{\mod\v}_U)^2 = \v \cdot \v$.

\iind This shows that $0 < \u \cdot \u \imp \u \cdot \u <\v \cdot \v$.

\iind Hence in both cases $\u \cdot \u < \v \cdot \v$.

\ind This shows that $\mod\u \shorter \mod\v \imp \u \cdot \u < \v \cdot \v$.

\ind Conversely, suppose $\u \cdot \u < \v \cdot \v$.

\iind By theorem~5.52(iii) $0 \le \u \cdot \u < \v \cdot \v$,

\iind so by theorem~5.52(ii) $\v \apart \0$, i.e., $c \apart d$,

\iind so by theorem~4.4(iv) $\seg aa \shorter \seg cd \equiv \mod\v$,

\iind so $\seg aa \shorter \mod\u \OR \mod\u \shorter \mod\v$.

\iind Suppose $\seg aa \shorter \mod\u$.

\iiind By theorem~4.4(i) $a \apart b$, i.e., $\u \apart \0$,

\iiind so by theorem~5.52(i) $(M^{\mod\u}_U)^2 = \u \cdot \u < \v \cdot \v
= (M^{\mod\v}_U)^2$,

\iiind so $M^{\mod\u}_U < M^{\mod\v}_U$,

\iiind so by theorem~5.43(iii) $\mod\u \shorter \mod\v$.

\iind This shows that $\seg aa \shorter \mod\u \imp \mod\u \shorter \mod\v$.

\iind Hence in both cases $\mod\u \shorter \mod\v$.

\ind This shows that $\u \cdot \u < \v \cdot \v \imp \mod\u \shorter \mod\v$.

This shows that $\forall\u,\v\ (\mod\u \shorter \mod\v \iff \u \cdot \u < \v
\cdot \v)$. \qed }

\theorem 5.57. For any line $l$,

\item{(i)} $\forall a,b\from l\ \forall^\#c,d\from l\ \vec ab \fip \vec cd =
(f(b)-f(a))\,(f(d)-f(c))$

\item{(ii)} $\forall a,b,c,d\from l\ \vec ab \cdot \vec cd =
(f(b)-f(a))\,(f(d)-f(c))$

\smallskip\f
where $f:points(l)\to\DVR$ is the coordinate function on $l$ determined by any
separate points $0,1\from l$ such that $\seg 01 \cong U$.

\indentedlayout{

\proof

(i)

Consider any points $a,b,c,d\from l$ such that $c \apart d$.

\ind Now $c < d \OR d < c$, under the order relation $<$ on $\Cal P_{0,1}(l)$.

\ind If $c < d$ then by theorem~5.45(i) $f(d)-f(c)= M^{\seg cd}_{\seg 01}$,

\ind and if $d < c$ then $f(c)-f(d)= M^{\seg cd}_{\seg 01}$,

\ind so in either case $(f(d)-f(c))^2= \bigl( M^{\seg cd}_{\seg 01} \bigr)^2
= \bigl( M^{\seg cd}_U \bigr)^2$.

\ind Construct the coordinate function $f':points(l)\to\DVR$ on $l$ determined
by $c,d$.

\ind By theorem~3.56 choose $\alpha,\beta:DVR$ such that $\forall e\from l\
f(e) = \alpha + f'(e)\beta$.

\ind Then $f(d)-f(c) = (f'(d)-f'(c))\beta = \beta$ and $f(b)-f(a) =
(f'(b)-f'(a))\beta$,

\ind so
$$\eqalign{
\vec ab \fip \vec cd
&\equiv (f'(b)-f'(a)) \bigl( M^{\seg cd}_U \bigr)^2 \cr
&= (f'(b)-f'(a)) \, (f(d)-f(c))^2 \cr
&= (f'(b)-f'(a)) \, \beta \, (f(d)-f(c)) \cr
&= (f(b)-f(a)) \, (f(d)-f(c)). \cr
}$$

This shows that $\forall a,b\from l\ \forall^\#c,d\from l\ \vec ab \fip \vec cd
= (f(b)-f(a))\,(f(d)-f(c))$.

\medbreak

(ii)

Consider any points $a,b,c,d\from l$.

\ind Choose a point $e\from l$ such that $c,d \apart e$.

\ind Then
$$\eqqalign\quad{
\vec ab \cdot \vec cd
&= \vec ab \fip \vec ce + \vec ab \fip \vec ed &\cr
&= (f(b)-f(a))\,(f(e)-f(c)) + (f(b)-f(a))\,(f(d)-f(e)) &\text{by part~(i)}\cr
&= (f(b)-f(a))\,(f(d)-f(c)). &\cr
}$$

This shows that $\forall a,b,c,d\from l\ \vec ab \cdot \vec cd =
(f(b)-f(a))\,(f(d)-f(c))$. \qed }

\theorem 5.58. For any orthonormal coordinate frame $(a,b_1,b_2,b_3)$,

\item{(i)} $\forall c,d,g,h\ \vec cd \cdot \vec gh = \vec{c_1}{d_1} \cdot
\vec{g_1}{h_1} + \vec{c_2}{d_2} \cdot \vec{g_2}{h_2} + \vec{c_3}{d_3} \cdot
\vec{g_3}{h_3}
= \newline \sum_{i=1}^3 (f_i(d_i)-f_i(c_i))\, (f_i(h_i) - f_i(g_i)) $

\item{(ii)} $\forall^\# c,d\ \bigl( M^{\seg cd}_U \bigr)^2 = \norm{f(d)-f(c)}^2$

\smallskip\f
where $\forall i:\{1,2,3\}\ (c_i \equiv \pi_i(c) \and d_i \equiv \pi_i(d) \and
g_i \equiv \pi_i(g) \and h_i \equiv \pi_i(h))$ and $U \equiv \seg a{b_1}$, using
the coordinate functions $f_1,f_2,f_3$ on the axes and the coordinate function
$f$ for the frame, and the norm-squared for tuples defined in \S0.21.

\indentedlayout{

\proof (The indices $i,j$ range over $\{1,2,3\}$.)

(i)

Consider any points $c,d,g,h$.

\ind Define the projections $c_i \equiv \pi_i(c)$ and $d_i \equiv \pi_i(d)$ and
$g_i \equiv \pi_i(g)$ and $h_i \equiv \pi_i(h)$, for each $i$.

\ind Then, for each unequal $i,j$, theorem~5.53(ii) gives
$\vec a{c_i} \cdot \vec a{g_j} = 0$ and $\vec a{c_i} \cdot \vec a{h_j} = 0$ and
$\vec a{d_i} \cdot \vec a{g_j} = 0$ and $\vec a{d_i} \cdot \vec a{h_j} = 0$,

\ind so (using theorem~5.50(ii,vi) tacitly in most steps)
$$\kern-20pt\eqqalign{}{
&\vec cd \cdot \vec gh &\cr
&= (\vec ca + \vec ad) \cdot (\vec ga + \vec ah)
&\text{by theorem~3.27(i)}\cr
&= \vec ca \cdot \vec ga + \vec ca \cdot \vec ah +
\vec ad \cdot \vec ga + \vec ad \cdot \vec ah
&\text{by theorem~5.50(iv)}\cr
&= \vec ac \cdot \vec ag - \vec ac \cdot \vec ah -
\vec ad \cdot \vec ag + \vec ad \cdot \vec ah
&\text{by theorem~5.50(v)}\cr
&= \textstyle \bigl(\sum_i \vec a{c_i}\bigr) \cdot \bigl(\sum_i \vec
a{g_i}\bigr)
- \bigl(\sum_i \vec a{c_i}\bigr) \cdot \bigl(\sum_i \vec a{h_i}\bigr)
&\cr&
\textstyle
- \bigl(\sum_i \vec a{d_i}\bigr) \cdot \bigl(\sum_i \vec a{g_i}\bigr)
+ \bigl(\sum_i \vec a{d_i}\bigr) \cdot \bigl(\sum_i \vec a{h_i}\bigr)
&\text{by theorem~3.64(i)}\cr
&= \textstyle \sum_{i,j} \vec a{c_i} \cdot \vec a{g_j}
- \sum_{i,j} \vec a{c_i} \cdot \vec a{h_j}
- \sum_{i,j} \vec a{d_i} \cdot \vec a{g_j}
+ \sum_{i,j} \vec a{d_i} \cdot \vec a{h_j}
&\text{by theorem~5.50(iv)}\cr
&= \textstyle \sum_i \vec a{c_i} \cdot \vec a{g_i}
- \sum_i \vec a{c_i} \cdot \vec a{h_i}
- \sum_i \vec a{d_i} \cdot \vec a{g_i}
+ \sum_i \vec a{d_i} \cdot \vec a{h_i}
&\cr
&= \textstyle \sum_i \vec{c_i}a \cdot \vec{g_i}a
+ \sum_i \vec{c_i}a \cdot \vec a{h_i}
+ \sum_i \vec a{d_i} \cdot \vec{g_i}a
+ \sum_i \vec a{d_i} \cdot \vec a{h_i}
&\text{by theorem~5.50(v)}\cr
&= \textstyle \sum_i (\vec{c_i}a + \vec a{d_i}) \cdot (\vec{g_i}a + \vec a{h_i})
&\text{by theorem~5.50(iv)}\cr
&= \textstyle \sum_i \vec{c_i}{d_i} \cdot \vec{g_i}{h_i}
&\text{by theorem~3.27(i)}\cr
&= \textstyle \sum_i (f_i(d_i)-f_i(c_i))\, (f_i(h_i)-f_i(g_i))
&\text{by theorem~5.57(ii).} \cr
}$$

This shows that $\forall c,d,g,h\ \vec cd \cdot \vec gh = \vec{c_1}{d_1} \cdot
\vec{g_1}{h_1} + \vec{c_2}{d_2} \cdot \vec{g_2}{h_2} + \vec{c_3}{d_3} \cdot
\vec{g_3}{h_3} = \sum_i (f_i(d_i)-f_i(c_i))\, (f_i(h_i)-f_i(g_i))$.

\medbreak\f

(ii)

For any separate points $c,d$,
$$\eqqalign\quad{
\bigl( M^{\seg cd}_U \bigr)^2
&= \vec cd \cdot \vec cd &\text{by theorem~5.52(i)} \cr
&= \textstyle \sum_i (f_i(d_i)-f_i(c_i))^2 &\text{by part~(i)} \cr
&= \norm{f(d)-f(c)}^2. &\cr
}$$
\qed }

\theorem 5.59. The ordered field $\DVR$ is Pythagorean.

\indentedlayout{

\proof

Choose an orthonormal coordinate frame $(a,b_1,b_2,b_3)$, with coordinate axes
$l_1,l_2,l_3$.

Choose a unit line segment $U \equiv \seg a{b_1}$,

and construct the coordinate function $f_1:points(l_1)\to\DVR$ on $l_1$
determined by $a,b_1$,

and the coordinate function $f_2:points(l_2)\to\DVR$ on $l_2$ determined by
$a,b_2$,

Consider any directed vector ratios $x,y$ such that $x \apart 0$.

\ind Choose the points $c_1 \equiv f_1\inv(x) \in l_1$ and $c_2 \equiv
f_2\inv(y) \in l_2$.

\ind Since $x \apart 0$ and $a = f_1\inv(0)$, we have $c_1 \apart a$.

\ind By theorem~3.64(iii) choose the point $c$ such that $\pi_1(c) = c_1$ and
$\pi_2(c) = c_2$ and $\pi_3(c) = a$.

\ind Then $c \apart a$.

\ind By theorem~5.58(ii) $(M^{\seg ac}_U)^2 = (f_1(c_1)-f_1(a))^2 +
(f_2(c_2)-f_2(a))^2 + (f_3(a)-f_3(a))^2 = x^2 + y^2$.

\ind Thus $\exists z\ x^2+y^2=z^2$.

This shows that $\forall x\apart0\ \forall y\ \exists z\ x^2+y^2=z^2$,

which is the condition for $\DVR$ to be Pythagorean. \qed }

\subhead{5.10. Cells and polygons}
We can now extend the theory of area begun in chapter~4. Instead of simply
\i{comparing} areas, as we did there, we can now \i{measure} areas by directed
vector ratios, relative to a unit of length.

\theorem 5.60. Any bounded, inhabited cell consisting of three halfplanes is
equal to a triangular cell.

\indentedlayout{

\proof

Consider any bounded, inhabited cell $C \equiv ((l_1,a_1), (l_2,a_2),
(l_3,a_3))$ in a plane $P$.

\ind Choose a point $d \in \int_P C$.

\ind Then $d \sim_{l_1P} a_1$ and $d \sim_{l_2P} a_2$ and $d \sim_{l_3P} a_3$.

\ind In particular, $d \out l_1$, so by the Euclidean axiom~3.1 choose a line
$m$ such that $d \in m$ and $l_1 \parallel m$.

\ind Since $d \in P$ and $l_1 \liesin P$ theorem~2.36(viii) gives $m \liesin P$.

\ind Since $C$ is bounded, applying theorem~4.129(v) to the polygon $(C)$
tells us that $C$ is circle-bounded.

\ind Choose a point $d_0 \from m$ such that $d_0 \apart d$.

\ind Then $d_0 \in P$.

\ind By theorem~4.129(vi) choose a point $d_1 \from \ext_P C$ such that
$\B(d_0,d,d_1)$, and choose a point $d_2 \from \ext_P C$ such that
$\B(d_2,d,d_1)$.

\ind Then $d_1,d_2 \in m$.

\ind By theorem~2.37(ii) $d_1,d_2 \sim_{l_1P} d \sim_{l_1P} a_1$,

\ind but $d_1,d_2 \in \ext_P C$, so $d_1 \simapart_{l_2P} a_2 \OR
d_1 \simapart_{l_3P} a_3$ and $d_2 \simapart_{l_2P} a_2 \OR d_2 \simapart_{l_3P}
a_3$,

\ind and since $d \in \int_P C$ this gives $d_1 \simapart_{l_2P} d \OR
d_1 \simapart_{l_3P} d$ and $d_2 \simapart_{l_2P} d \OR d_2 \simapart_{l_3P} d$.

\ind Suppose $d_1,d_2 \simapart_{l_2P} d$.

\iind Then $d_1 \sim_{l_2P} d_2$,

\iind so by theorem~2.17(vi) $d \sim_{l_2P} d_1,d_2$,

\iind contrary to hypothesis.

\ind This rules out the case $d_1,d_2 \simapart_{l_2P} d$.

\ind Similarly we rule out $d_1,d_2 \simapart_{l_3P} d$.

\ind Suppose $d_1 \simapart_{l_2P} d$ and $d_2 \simapart_{l_3P} d$.

\iind Choose points $e_2\from l_2$ and $e_3\from l_3$ such that
$\B(d_1,e_1,d)$ and $\B(d_2,e_2,d)$.

\iind Then $e_1,e_2 \in m$,

\iind and since $d \out l_2,l_3$ this gives $l_2 \meets m$ and $l_3 \meets m$,

\iind so by Euclidean axiom~3.2 $l_2 \meets l_1$ and $l_3 \meets l_1$.

\ind This shows that $d_1 \simapart_{l_2P} d \and d_2 \simapart_{l_3P} d
\imp l_2 \meets l_1 \and l_3 \meets l_1$.

\ind Similarly $d_1 \simapart_{l_3P} d \and d_2 \simapart_{l_2P} d
\imp l_2 \meets l_1 \and l_3 \meets l_1$.

\ind Thus in all cases $l_2 \meets l_1 \and l_3 \meets l_1$.

\ind Similarly $l_2 \meets l_3$.

\ind Choose the points $a,b,c$ such that $l_3 \meets_a l_1$ and $l_1 \meets_b
l_2$ and $l_2 \meets_c l_3$.

\ind Since $d \out l_1,l_2,l_3$ we have $d \apart a,b,c$.

\ind By theorem~4.129(vi) choose a point $d_3$ such that $\B(c,d,d_3)$ and $d_3
\in \ext_P C$.

\ind Since $c \in l_2,l_3$ and $d \out l_2,l_3$ theorem~2.17(vii) gives $d_3
\sim_{l_2P} d \sim_{l_2P} a_2$ and $d_3 \sim_{l_3P} d \sim_{l_3P} a_3$,

\ind so we must have $d_3 \simapart_{l_1P} a_1 \sim_{l_1P} d$,

\ind so choose a point $e_1 \from l_1$ such that $\B(d,e_1,d_3)$.

\ind Then $\B_4(c,d,e_1,d_3)$, so $\B(c,d,e_1)$,

\ind so, since $d \out l_1$, theorem~2.17(vii) gives $c \sim_{l_1P} d
\sim_{l_1P} a_1$,

\ind so $c \out l_1$, so $c \apart a,b$.

\ind Similarly we show $a \sim_{l_2P} a_2$ and $a \out l_2$ and $a \apart b,c$,
and $b \sim_{l_3P} a_3$ and $b \out l_3$.

\ind Then $l_1 = ab$ and $l_2 = bc$ and $l_3 = ca$.

\ind So $a,b,c$ are contralinear,

\ind and $(l_1,a_1) = (ab,c)$ and $(l_2,a_2) = (bc,a)$ and $(l_3,a_3) =
(ca,b)$, as halfplanes in $P$.

\ind Thus $C = ((ab,c),(bc,a),(ca,b)) \equiv \tricell abc$.

This shows that any bounded, inhabited cell consisting of three halfplanes is
equal to a triangular cell. \qed }

\theorem 5.61.

$\forall a,b,c,d\ (a \apart b \and c \out ab \and \vec ab = \vec cd \imp
\quadcell abdc \text{ is a quadrilateral cell})$

\indentedlayout{

\proof

Consider any points $a,b,c,d$ such that $a \apart b$ and $c \out ab$ and $\vec
ab = \vec cd$.

\ind By theorem~3.25(iii) $c \apart d$, so $ab \apart cd$,

\ind so by theorem~3.25(x) and theorem~3.24(viii) $\vec ab =_1 \vec cd$,

\ind so $a,d \apart b,c$ and $ab \parallel cd$ and $ac \parallel bd$.

\ind Choose a plane $P$ such that $ab,cd \liesin P$.

\ind Then $a,b,c,d \in P$ and $ac, bd \liesin P$ also.

\ind By theorem~2.37(ii) $d \sim_{ab,P} c$ and $c \sim_{bd,P} a$ and $a
\sim_{cd,P} b$ and $b \sim_{ac,P} d$,

\ind so $\quadcell abdc$ is a quadrilateral cell.

This proves the theorem. \qed }

\theorem 5.62. $\forall a,b,c,d,c',d'\ (a \apart b \and c \out ab \and cd=c'd'
\and \vec ab = \vec cd, \vec{c'}{d'} \imp (\quadcell abdc) \samecontent
(\quadcell ab{d'}{c'}))$

\indentedlayout{

\proof

(First we prove it for the case where $c \apart c'$, then we prove it in
general.)

Consider any points $a,b,c,d,c',d'$, such that $c \apart c'$ and $a \apart b$
and $c \out ab$ and $cd = c'd'$ and $\vec ab = \vec cd, \vec{c'}{d'}$.

\ind By theorem~3.27(viii) $\vec ac = \vec bd$ and $\vec a{c'} = \vec b{d'}$,

\ind so by theorem~5.27(iii) $\seg ab \cong \seg cd, \seg{c'}{d'}$ and $\seg
ac \cong \seg bd$ and $\seg a{c'} \cong \seg b{d'}$.

\ind By theorem~3.25(iii) $c \apart d$ and $c' \apart d'$,

\ind so $ab \apart cd$,

\ind so by theorem~3.25(x) and theorem~3.24(viii) $\vec ab =_1 \vec cd,
\vec{c'}{d'}$,

\ind so $ab \parallel cd$ and $ac \parallel bd$ and $ac' \parallel bd'$.

\ind Choose the plane $P \equiv abc$.

\ind By theorem~3.25(xiv) $d \in P$,

\ind so $c'd' = cd \liesin P$, so $c',d' \in P$,

\ind and, since $ab \parallel cd$ and $c' \in cd$, we have $c' \out ab$.

\ind Since $\vec cd = \vec{c'}{d'}$ theorem~3.27(viii) gives $\vec c{c'} = \vec
d{d'}$,

\ind so by theorem~5.27(iii) $\seg cd \cong \seg{c'}{d'}$ and $\seg c{c'}
\cong \seg d{d'}$,

\ind and since $c \apart c'$ theorem~3.25(iii) gives $d \apart d'$,

\ind and theorem~3.31(iii) gives $\vec cd \isosense \vec{c'}{d'}$ and $\vec
c{c'} \isosense \vec d{d'}$,

\ind so since $c,d,c',d' \in cd$ theorem~3.31(xi) gives $\T(c,d,c',d')$
and $\T(c,c',d,d')$.

\ind By theorem~2.27(vi) $\T(c,c',c,d) \OR \T(c',c,c,d)$.

\ind Suppose $\T(c,c',c,d)$.

\iind Then using $\T(c,c',d,d')$ theorem~2.27(iv,v) gives $\T(c,d,d,d')$,

\iind so by theorem~2.27(viii) $\B(c,d,d')$.

\iind Using $\T(c,c',c,d)$ and $\T(c,d,c',d')$, theorem~2.27(v) gives
$\T(c,c',c',d)$,

\iind so by theorem~2.27(viii) $\B(c,c',d)$.

\iind Also $b \out cd = dd'$, i.e., $b,d,d'$ are contralinear.

\iind and $a \out cd = cc'$, i.e., $a,c,c'$ are contralinear.

\iind By theorem~5.61 $\quadcell abdc$ and $\quadcell ab{d'}{c'}$ are
quadrilateral cells,

\iind so by theorem~2.95(i) $\quadcell ab{d'}c$ is a quadrilateral cell.

\iind Then by theorem~2.95(iii) $(\tricell bdd',\quadcell abdc) =
(\quadcell ab{d'}c) = (\tricell acc',\quadcell ab{d'}{c'})$,

\iind i.e., $(\tricell bdd') \cup (\quadcell abdc) =
(\tricell acc') \cup (\quadcell ab{d'}{c'})$,

\iind so by theorem~4.136(iv) $(\tricell bdd') \cup (\quadcell abdc)
\samearea (\tricell acc') \cup (\quadcell ab{d'}{c'})$.

\iind By theorem~2.93(iii) $\tricell bdd'$ and $\tricell
acc'$ are bounded cells, so $(\tricell bdd')$ and $(\tricell acc')$ are bounded
polygons.

\iind By theorem~2.95(iv) $\disj(\tricell bdd', \quadcell abdc)$ and
$\disj(\tricell acc', \quadcell ab{d'}{c'})$,

\iind so $\disj((\tricell bdd'), (\quadcell abdc))$ and $\disj((\tricell
acc'), (\quadcell ab{d'}{c'}))$.

\iind Since $\seg d{d'} \cong \seg c{c'}$ and $\seg bd \cong \seg ac$ and $\seg
b{d'} \cong \seg a{c'}$ we have $\triangle bd{d'} \cong \triangle ac{c'}$,

\iind so by theorem~4.121(iv) $\tricell bd{d'} \cong \tricell ac{c'}$,

\iind so by theorem~4.136(x) $(\tricell bd{d'}) \samearea (\tricell ac{c'})$.

\iind This establishes that $(\quadcell abdc) \samecontent (\quadcell
ab{d'}{c'})$.

\ind This shows that $\T(c,c',c,d) \imp (\quadcell abdc) \samecontent (\quadcell
ab{d'}{c'})$.

\ind Similarly, swapping primed and unprimed variables,
$\T(c',c,c',d') \imp (\quadcell ab{d'}{c'}) \samecontent (\quadcell abdc)$.

\ind Since $\T(c,d,c',d')$ theorem~2.27(iv,v) allows us to rewrite this
as $\T(c',c,c,d) \imp (\quadcell abdc) \samecontent (\quadcell ab{d'}{c'})$.

\ind So in both cases we have $(\quadcell abdc) \samecontent (\quadcell
ab{d'}{c'})$.

This shows that $\forall a,b,c,d,c',d'\ (c \apart c' \and a \apart b \and {c
\out ab} \and cd=c'd' \and \vec ab = \vec cd, \vec{c'}{d'} \imp (\quadcell abdc)
\samecontent (\quadcell ab{d'}{c'}))$.~$(*)$

Consider any points $a,b,c,d,c',d'$, such that $a \apart b$ and $c \out ab$ and
$cd = c'd'$ and $\vec ab = \vec cd, \vec{c'}{d'}$.

\ind By theorem~3.25(iii) $c \apart d$ and $c' \apart d'$,

\ind so $ab \apart cd$,

\ind so by theorem~3.25(x) and theorem~3.24(viii) $\vec ab =_1 \vec cd$,

\ind so $ab \parallel cd$.

\ind Choose a point $c'' \in cd$ such that $c,c' \apart c''$.

\ind By theorem~3.25(i) choose the point $d''$ such that $\vec ab =
\vec{c''}{d''}$.

\ind Since $c',c'' \in cd \parallel ab$ we have $c',c'' \out ab$.

\ind By theorem~3.25(iii) $c'' \apart d''$,

\ind so $ab \apart c''d''$,

\ind so by theorem~3.25(x) and theorem~3.24(viii) $\vec ab =_1
\vec{c''}{d''}$,

\ind so $ab \parallel c''d''$,

\ind so since $c'' \in cd,c''d''$ theorem~3.3(i) gives $c''d'' = cd = c'd'$.

\ind Then, by $(*)$, $(\quadcell abdc) \samecontent
(\quadcell ab{d''}{c''}) \samecontent (\quadcell ab{d'}{c'})$.

This shows that $\forall a,b,c,d,c',d'\ (a \apart b \and c \out ab \and cd=c'd'
\and \vec ab = \vec cd, \vec{c'}{d'} \imp (\quadcell abdc) \samecontent
(\quadcell ab{d'}{c'}))$. \qed }

\theorem 5.63. $\forall a,b,c,d,a',b',c',d'\ (a \apart b \and c \out ab \and
\vec ab = \vec cd \and \vec{a'}{b'} = \vec{c'}{d'} \and {\seg ab \cong
\seg{a'}{b'}} \and \sep(ab,cd) \cong \sep(a'b',c'd') \imp (\quadcell abdc)
\samecontent (\quadcell{a'}{b'}{d'}{c'}))$

\indentedlayout{

\proof

Consider any points $a,b,c,d,a',b',c',d'$ such that $a \apart b$ and $c \out ab$
and $\vec ab = \vec cd$ and $\vec{a'}{b'} = \vec{c'}{d'}$ and $\seg ab \cong
\seg{a'}{b'}$ and $\sep(ab,cd) \cong \sep(a'b',c'd')$.

\ind By theorem~4.4(v) $a' \apart b'$,

\ind and by theorem~3.25(iii) $c \apart d$ and $c' \apart d'$.

\ind Since $c \out ab$ this gives $ab \apart cd$,

\ind so by theorem~5.16(iv) $a'b' \apart c'd'$,

\ind so by theorem~3.25(x) and theorem~3.24(viii) $\vec ab =_1 \vec cd$ and
$\vec{a'}{b'} =_1 \vec{c'}{d'}$,

\ind so $ab \parallel cd$ and $ac \parallel bd$ and
$a'b' \parallel c'd'$ and $a'c' \parallel b'd'$.

\ind By theorem~3.27(viii) $\vec ac = \vec bd$ and $\vec{a'}{c'} =
\vec{b'}{d'}$,

\ind so by theorem~5.27(iii) $\seg ac \cong \seg bd$ and $\seg{a'}{c'} \cong
\seg{b'}{d'}$.

\ind Also $c' \out a'b'$,

\ind so define the planes $P \equiv abc$ and $P' \equiv a'b'c'$.

\ind By theorem~3.25(xiv) $d \in P$ and $d' \in P'$.

\ind Define points $e \equiv \pi_{cd}(a)$ and $e' \equiv \pi_{c'd'}(a')$.

\ind Then $\seg ae \cong \sep(ab,cd) \cong \sep(a'b',c'd') \cong \seg{a'}{e'}$.

\ind Since $ab \parallel cd$, $a \out cd$, so $a \apart e$.

\ind Since $a'b' \parallel c'd'$, $a' \out c'd'$, so $a' \apart e'$.

\ind Also $e \in cd \liesin P$, so $e \out ab$, i.e., $e,a,b$ are contralinear,

\ind and $e' \in c'd' \liesin P'$, so $e' \out a'b'$, i.e., $e',a',b'$ are
contralinear.

\ind By theorem~5.16(ii) $\pi_{ab}(e) = a$ and $\pi_{a'b'}(e') = a'$,

\ind so $\angle eab$ and $\angle{e'}{a'}{b'}$ are both right,

\ind so by theorem~4.25(ii) (side-angle-side) $\triangle eab \cong
\triangle{e'}{a'}{b'}$.

\ind Then $T_{eab}^{e'a'b'}(ae, a'e')$.

\ind By theorem~4.87(v) choose the points $c^*,d^*\from P'$ such that
$T_{eab}^{e'a'b'}(c, c^*)$ and $T_{eab}^{e'a'b'}(d, d^*)$.

\ind Then $c^* \apart d^*$, so $T_{eab}^{e'a'b'}(cd,c^*d^*)$,

\ind so since $ae \perp_e cd$ theorem~4.88(vii) gives $a'e' \perp_{e'} c^*d^*$,

\ind so since $a'e' \perp_{e'} c'd'$ theorem~4.44(i) gives $c'd' = c^*d^*$.

\ind By theorem~5.61 $\quadcell abdc$ is a quadrilateral cell,

\ind so by theorem~4.119 $\quadcell{a'}{b'}{d^*}{c^*}$ is also a quadrilateral
cell and \newline $T_{eab}^{e'a'b'}(\quadcell abdc,
\quadcell{a'}{b'}{d^*}{c^*})$, i.e., $\quadcell abdc \cong
\quadcell{a'}{b'}{d^*}{c^*}$,

\ind so by theorem~4.136(x) $(\quadcell abdc) \samearea
(\quadcell{a'}{b'}{d^*}{c^*})$.

\ind Since $\vec ab = \vec cd$ theorem~5.33(ii) gives $\vec{a'}{b'} =
\vec{c^*}{d^*}$,

\ind so by theorem~5.62 $(\quadcell{a'}{b'}{d'}{c'}) \samecontent
(\quadcell{a'}{b'}{d^*}{c^*})$.

\ind Thus $(\quadcell abdc) \samearea (\quadcell{a'}{b'}{d^*}{c^*})
\samecontent (\quadcell{a'}{b'}{d'}{c'})$,

\ind i.e., by theorem~4.137(iv,ix) $(\quadcell abdc) \samecontent
(\quadcell{a'}{b'}{d'}{c'})$.

This shows that $\forall a,b,c,d,a',b',c',d'\ (a \apart b \and {c \out ab} \and
\vec ab = \vec cd \and \vec{a'}{b'} = \vec {c'}{d'} \and {\seg ab \cong
\seg{a'}{b'}} \and \sep(ab,cd) \cong \sep(a'b',c'd') \imp (\quadcell abdc)
\samecontent (\quadcell{a'}{b'}{d'}{c'}))$. \qed }

\theorem 5.64. $\forall^\text{cl} a,b,c\ \exists d,f\ (\vec ab = \vec df \and
ab \parallel df \and \height(c,ab) \cong 2\cdot\sep(df,ab) \and (\tricell abc)
\samearea (\quadcell abfd))$

\indentedlayout{

\proof

Consider any contralinear points $a,b,c$.

\ind Define the plane $P \equiv abc$.

\ind Choose the midpoint $d$ of $a$ and $c$, and the midpoint $e$ of $b$ and
$c$.

\ind By theorem~4.38(i) $d \in ac \liesin P$ and $\B(a,d,c)$ and
$e \in bc \liesin P$ and $\B(b,e,c)$.

\ind By theorem~5.31(i) $\vec ad = \vec dc$ and $2\vec ad = 2\vec dc = \vec
ac$ and $\vec be = \vec ec$ and $2\vec ec = \vec bc$,

\ind so $\vec ab = \vec ac - \vec bc = 2\vec dc - 2\vec ec = 2(\vec dc - \vec
ec) = 2\vec de$.

\ind By theorem~3.25(i) choose the point $f$ such that $\vec de = \vec ef$.

\ind Then by theorem~3.25(xiv) $f \in P$,

\ind and $\vec ab = 2\vec de = \vec de + \vec ef = \vec df$,

\ind so by theorem~3.25(x) $\vec ab =_2 \vec df$,

\ind so by theorem~3.24(vii) $d \apart f$ and $ab \preparallel df$.

\ind By theorem~5.31(i) $e$ is a midpoint of $d$ and $f$,

\ind so by theorem~4.38(i) $\B(d,e,f)$.

\ind Now $b \out ac = ad$, so $d \out ab$, so $ab \apart df$.

\ind Thus by theorem~3.4(iv) $ab \parallel df$,

\ind so $b \out df = ef$.

\ind Also $b \out ac = cd$, so $d \out bc = ec$, so $c \out de$.

\ind Choose the points $c^* \equiv \pi_{ab}(c)$ and $d^* \equiv \pi_{ab}(d)$.

\ind Since $\vec ad = \vec dc$ theorem~5.30(i) gives $\vec a{d^*} =
\vec{d^*}{c^*}$,

\ind so $\vec a{c^*} = \vec a{d^*} + \vec{d^*}{c^*} = 2\vec a{d^*}$,

\ind so $\vec c{c^*} = \vec a{c^*} - \vec ac = 2\vec a{d^*} - 2\vec ad = 2(\vec
a{d^*} - \vec ad) = 2\vec d{d^*}$,

\ind so by theorem~5.27(iii) and theorem~5.28(iii) $\seg c{c^*} \cong
\mod{2\vec d{d^*}} \cong 2\cdot\seg d{d^*}$,

\ind so $\height(c, ab) \equiv \seg c{c^*} \cong 2\cdot\seg d{d^*} \equiv
2\cdot\sep(df,ab)$.

\ind Since $\vec ab = \vec df$ theorem~3.27(viii) gives $\vec dc = \vec ad =
\vec bf$,

\ind and since also $\vec ec = \vec be$ and $\vec de = \vec ef$
theorem~5.27(iii) gives $\seg dc \cong \seg bf$ and $\seg ec \cong \seg be$ and
$\seg de \cong \seg ef$,

\ind so $\triangle ced \cong \triangle bef$,

\ind so since $c \out de$ and $b \out ef$ theorem~4.121(iv) gives $\tricell ced
\cong \tricell bef$,

\ind so by theorem~4.136(x) $(\tricell ced) \samearea (\tricell bef)$.

\ind By theorem~5.61 $\quadcell abfd$ is a quadrilateral cell,

\ind so by theorem~2.95(i) $\quadcell abed$ is also a quadrilateral cell.

\ind By theorem~2.94(ii) $\disj(\tricell ced, \quadcell abed)$,

\ind and by theorem~2.95(iv) $\disj(\tricell bef, \quadcell abed)$.

\ind So
$$\eqqalign\quad{
(\tricell abc) &= (\tricell ced, \quadcell abed)
&\text{by theorem~2.94(i)} \cr
&= (\tricell ced) \cup (\quadcell abed) &\cr
&\samearea (\tricell bef) \cup (\quadcell abed)
&\text{by theorem~4.136(xvii)} \cr
&= (\tricell bef, \quadcell abed) &\cr
&= (\quadcell abfd)
&\text{by theorem~2.95(iii).} \cr
}$$

\ind Thus $\exists d,f\ (\vec ab = \vec df \and ab \parallel df \and
\height(c,ab) \cong 2\cdot\sep(ab,df) \and (\tricell abc) \samearea (\quadcell
abfd))$.

This shows that $\forall^\text{cl} a,b,c\ \exists d,f\ (\vec ab = \vec df \and
ab \parallel df \and {\height(c,ab) \cong 2\cdot\sep(df,ab)} \and (\tricell abc)
\samearea (\quadcell abfd))$. \qed }

\bigbreak\f
Now we can prove the theorem promised in \S4.14, that two triangles with
congruent bases and heights have the same content ($\samecontent$); we cannot
prove that they have the same area ($\samearea$).

\theorem 5.65. $\forall^\text{cl} a,b,c\ \forall^\text{cl} a',b',c'\ (\C ab
\and \height(c,ab) \cong \height(c',a'b') \imp (\tricell abc) \samecontent
(\tricell{a'}{b'}{c'}))$

\indentedlayout{

\proof

Consider any contralinear points $a,b,c$ and contralinear points $a',b',c'$ such
that $\C ab$ and $\height(c,ab) \cong \height(c',a'b')$.

\ind By theorem~5.64 choose points $d,f$ such that $\vec ab = \vec df$ and $ab
\parallel df$ and $\height(c,ab) \cong 2\cdot\sep(df,ab)$ and $(\tricell abc)
\samearea (\quadcell abfd)$,

\ind and choose points $d',f'$ such that $\vec{a'}{b'} = \vec{d'}{f'}$ and
$a'b' \parallel d'f'$ and $\height(c',a'b') \cong 2\cdot\sep(d'f',a'b')$ and
$(\tricell{a'}{b'}{c'}) \samearea (\quadcell{a'}{b'}{f'}{d'})$.

\ind Then $d \out ab$,

\ind and $2\cdot\sep(df,ab) \cong \height(c,ab) \cong \height(c',a'b') \cong
2\cdot\sep(d'f',a'b')$,

\ind so by theorem~5.16(iii) and theorem~4.98(iv) $\sep(ab,df) \cong
\sep(df,ab) \cong \sep(d'f',a'b') \cong \sep(a'b',d'f')$,

\ind so
$$\eqqalign\quad{
(\tricell abc) &\samearea (\quadcell abfd) & \cr
&\samecontent (\quadcell{a'}{b'}{f'}{d'}) &\text{by theorem~5.63} \cr
&\samearea (\tricell{a'}{b'}{c'}), & \cr
}$$

\ind where, by theorem~2.93(iii), $(\tricell abc)$ and $(\tricell{a'}{b'}{c'})$
are bounded polygons,

\ind so by theorem~4.137(iv,ix) $(\tricell abc) \samecontent
(\tricell{a'}{b'}{c'})$.

This shows that $\forall^\text{cl} a,b,c\ \forall^\text{cl} a',b',c'\ (\C ab
\and \height(c,ab) \cong \height(c',a'b') \imp (\tricell abc) \samecontent
(\tricell{a'}{b'}{c'}))$. \qed }

\bigbreak\f
We are now in a position to define measurement of area. First choose a positive
line segment $U$ as a unit of length.

\defn For any contralinear points $a,b,c$, define the \i{measure} of $\tricell
abc$ (relative to $U$) as the directed vector ratio
$$ \mu(\tricell abc)
= \medrat{\tfrac12} \times M^{\seg ab}_U \times M^{\height(c,ab)}_U =
\medrat{\tfrac12} \times M^{\seg bc}_U \times M^{\height(a,bc)}_U
= \medrat{\tfrac12} \times M^{\seg ca}_U \times M^{\height(b,ca)}_U. $$
(Note that the heights are positive line segments by theorem~4.74(i).)

\theorem 5.66.

\item{(i)} The three formulae for $\mu(\tricell abc)$ are equal.

\item{(ii)} $\forall^\text{cl} a,b,c\ \forall^\text{cl} d,e,f\ (\triangle abc
\cong \triangle def \imp \mu(\tricell abc) = \mu(\tricell def))$

\item{(iii)} $\forall a,b,c,d\ (\B(a,b,c) \and d \out ac \imp
\mu(\tricell abd) + \mu(\tricell bcd) = \mu(\tricell acd))$

\indentedlayout{

\proof

(i)

Consider any contralinear points $a,b,c$.

\ind Then $\height(c,ab) \equiv \seg cd$ and $\height(a,bc) \equiv \seg ae$,
where $d \equiv \pi_{ab}(c)$ and $e \equiv \pi_{bc}(a)$.

\ind Since $c \out ab$ we have $c \apart d$; and since $a \out bc$ we have $a
\apart e$.

\ind By theorem~4.3(iv) choose the point $a^*$ such that $a^* \sim_b c$ and
$\seg ab \cong \seg{a^*}b$.

\ind Then $a^* \apart b$ and $a^* \in bc \liesin abc$ and $a \out bc = ba^*$
and $\triangle ab{a^*} \cong \triangle{a^*}ba$.

\ind By theorem~4.87(v) choose the point $e^* \in abc$ such that
$T_{aba^*}^{a^*ba}(e,e^*)$.

\ind Then by theorem~4.87(vi,vii) $\seg ae \cong \seg{a^*}{e^*}$ and
$a^* \apart e^*$,

\ind and since $e \in bc = a^*b$ and $T_{aba^*}^{a^*ba}(a^*b,ab)$ this gives
$e^* \in ab$,

\ind and since $ae \perp_e bc = a^*b$ theorem~4.88(vii) gives $a^*e^*
\perp_{e^*} ab$,

\ind but $cd \perp_d ab$, so $a^*e^* \preparallel cd$,

\ind so by theorem~3.37(vii) $\propB{\vec b{a^*}}{\vec
bc}{\vec{a^*}{e^*}}{\vec cd}$,

\ind so by theorem~5.44(i) $M^{\seg b{a^*}}_{\seg bc} =
M^{\seg{a^*}{e^*}}_{\seg cd}$,

\ind so by theorem~5.43(iii) $M^{\seg ab}_{\seg bc} = M^{\seg ae}_{\seg cd}$,

\ind so by theorem~5.43(vi) $M^{\seg ab}_U M^{\seg cd}_U =
M^{\seg bc}_U M^{\seg ab}_{\seg bc} M^{\seg cd}_U = M^{\seg bc}_U M^{\seg
ae}_{\seg cd} M^{\seg cd}_U = M^{\seg bc}_U M^{\seg ae}_U$,

\ind so $\medrat{\tfrac12} M^{\seg ab}_U M^{\height(c,ab)}_U =
\medrat{\tfrac12} M^{\seg bc}_U M^{\height(a,bc)}_U$.

\ind Similarly $\medrat{\tfrac12} M^{\seg bc}_U M^{\height(a,bc)}_U
= \medrat{\tfrac12} M^{\seg ca}_U M^{\height(b,ca)}_U$.

This shows that the three formulae for $\mu(\tricell abc)$ are equal.

\medbreak

(ii)

Consider any contralinear points $a,b,c$ and any contralinear $d,e,f$ such that
$\triangle abc \cong \triangle def$.

\ind Then $\seg ab \cong \seg de$,

\ind and by theorem~4.74(ii) $\height(c, ab) \cong \height(f, de)$,

\ind so $\mu(\tricell abc) = \mu(\tricell def)$.

This shows that $\forall^\text{cl} a,b,c\ \forall^\text{cl} d,e,f\ (\triangle
abc \cong \triangle def \imp \mu(\tricell abc) = \mu(\tricell def))$.

\medbreak

(iii)

Consider any points $a,b,c,d$ such that $\B(a,b,c)$ and $d \out ac$.

\ind By theorem~4.93(i) $\seg ab + \seg bc \equiv \seg ac$.

\ind Since $ab = bc = ac$ we have $\height(d,ab) = \height(d,bc) =
\height(d,ac)$.

\ind These heights are positive since $d \out ac = ab = bc$.

\ind Hence
$$\eqqalign\ {
\mu(\tricell abd) + \mu(\tricell bcd)
&\equiv \medrat{\tfrac12} M^{\seg ab}_U M^{\height(d,ab)}_U
+ \medrat{\tfrac12} M^{\seg bc}_U M^{\height(d,bc)}_U &\cr
&= \medrat{\tfrac12} \bigl( M^{\seg ab}_U + M^{\seg bc}_U \bigr)
M^{\height(d,ac)}_U
&\text{by theorem~5.43(iii)} \cr
&= \medrat{\tfrac12} M^{\seg ac}_U M^{\height(d,ac)}_U
&\text{by theorem~5.43(iv)} \cr
&\equiv \mu(\tricell acd). &\cr
}$$

This shows that $\forall a,b,c,d\ (\B(a,b,c) \and d \out ac \imp \mu(\tricell
abd) + \mu(\tricell bcd) = \mu(\tricell acd))$. \qed }

\theorem 5.67. $\forall^\text{cl} a,b,c\ \forall^\text{cl} d,e,f\
(\mu(\tricell abc) = \mu(\tricell def) \imp (\tricell abc) \samecontent
(\tricell def))$

\indentedlayout{

\proof

First we prove this under the additional hypothesis that $\angle cab$ and
$\angle fde$ are right.

Consider any contralinear points $a,b,c$ and any contralinear points $d,e,f$
such that $\angle cab$ and $\angle fde$ are right and $\mu(\tricell abc) =
\mu(\tricell def)$.

\ind Then $ac \perp_a ab$ and $df \perp_d de$,

\ind so by theorem~4.70(iv) $\pi_{ab}(c) = a$ and $\pi_{de}(f) = d$,

\ind so $\height(c,ab) = \seg ac$ and $\height(f,de) = \seg df$.

\ind Thus $\medrat{\tfrac12} M^{\seg ab}_U M^{\seg ac}_U
= \mu(\tricell abc) = \mu(\tricell def) = \medrat{\tfrac12} M^{\seg de}_U
M^{\seg df}_U$,

\ind so by theorem~5.43(vi,vii) $M^{\seg ab}_{\seg de} = M^{\seg df}_{\seg ac}$.

\ind By theorem~4.3(iv) choose points $b',c'$ such that $b' \sim_a b$ and $\seg
a{b'} \cong \seg de$ and $c' \sim_a c$ and $\seg a{c'} \cong \seg df$.

\ind Then $\angle{c'}a{b'} = \angle cab$, which is right,

\ind so by theorem~4.37(xv) the points $a,b',c'$ are contralinear.

\ind Also $\vec a{b'} \isosense \vec ab$ and $\vec a{c'} \isosense \vec ac$
and $M^{\seg ab}_{\seg a{b'}} = M^{\seg a{c'}}_{\seg ac}$,

\ind so by theorem~5.44(i) $\propB{\vec ab}{\vec a{b'}}{\vec a{c'}}{\vec
ac}$.

\ind Since $b' \sim_a b$ choose a point $b^*$ such that $\B(a,b^*,b)$ and
$\B(a,b^*,b')$,

\ind giving $b^* \sim_a b,b'$, so $\vec a{b^*} \isosense \vec ab, \vec a{b'}$,

\ind and by theorem~4.3(ii) $\seg a{b^*} \shorter \seg ab,\seg a{b'}$.

\ind By theorem~3.35(i) choose the vector $\v$ such that
$\propB{\vec a{b^*}}{\vec ab}{\vec ac}\v$,

\ind and by theorem~3.25(i) choose the point $c^*$ such that $\v = \vec a{c^*}$.

\ind Then by theorem~3.35(v) $\vec ac \isosense \vec a{c^*}$, so
$c' \sim_a c \sim_a c^*$.

\ind By theorem~3.37(iii) $b^*c \preparallel bc^*$.

\ind Also by theorem~5.32(vi) $\seg ac \shorter \mod\v \cong \seg a{c^*}$,

\ind so by theorem~4.3(v) $\B(a,c,c^*)$.

\ind By theorem~5.40(ii) $\propB{\vec a{b^*}}{\vec a{b'}}{\vec a{c'}}{\vec
a{c^*}}$,

\ind so by theorem~3.37(iii) $b^*c' \preparallel b'c^*$,

\ind and by theorem~5.32(vi) $\seg a{c'} \shorter \seg a{c^*}$,

\ind so by theorem~4.3(v) $\B(a,c',c^*)$.

\ind Now $c \out ab = bb^* = ab^*$, so $b^* \out ac = cc^*$,

\ind so $c,b,b^*$ and $b^*,c,c^*$ are contralinear.

\ind By theorem~5.16(i,iii) $\height(b,b^*c) \cong \sep(bc^*,b^*c) \cong
\height(c^*,b^*c)$,

\ind so by theorem~5.65 $(\tricell{b^*}cb) \samecontent (\tricell{b^*}c{c^*})$,

\ind so
$$\eqqalign\quad{
(\tricell abc) &= (\tricell a{b^*}c,\tricell{b^*}cb)
&\text{by theorem~2.93(i)} \cr
&\equiv (\tricell a{b^*}c) \cup (\tricell{b^*}cb) &\cr
&\samecontent (\tricell a{b^*}c) \cup (\tricell{b^*}c{c^*})
&\text{by theorem~4.137(xiv)}\cr
&\equiv (\tricell a{b^*}c, \tricell{b^*}c{c^*}) &\cr
&= (\tricell a{b^*}{c^*}) &\text{by theorem~2.93(i)} \cr
}$$
using the fact that, by theorem~2.93(i), $\disj(\tricell a{b^*}c,
\tricell{b^*}cb)$ and $\disj(\tricell a{b^*}c, \tricell{b^*}c{c^*})$;

\ind i.e., by theorem~4.137(i) $(\tricell abc) \samecontent (\tricell
a{b^*}{c^*})$.

\ind Similarly (replacing $b,c$ by $b',c'$) we show $(\tricell a{b'}{c'})
\samecontent (\tricell a{b^*}{c^*})$.

\ind In addition, by theorem~4.25(ii) (side-angle-side), $\triangle a{b'}{c'}
\cong \triangle def$,

\ind so by theorem~4.121(iv) $\tricell a{b'}{c'} \cong \tricell def$,

\ind so by theorem~4.136(x) $(\tricell a{b'}{c'}) \samearea (\tricell def)$,

\ind so by theorem~4.137(iv) $(\tricell a{b'}{c'}) \samecontent (\tricell
def)$.

\ind Hence, using theorem~4.137(viii), $(\tricell abc) \samecontent (\tricell
a{b^*}{c^*}) \samecontent (\tricell a{b'}{c'}) \samecontent (\tricell def)$,

\ind i.e., by theorem~4.137(ix), $(\tricell abc) \samecontent (\tricell def)$.

This shows that $\forall^\text{cl} a,b,c\ \forall^\text{cl} d,e,f\ (\angle cab,
\angle fde \isright \and \mu(\tricell abc) = \mu(\tricell def) \imp (\tricell
abc) \samecontent (\tricell def))$.~$(*)$

Now we are ready to prove the general case.

Consider any contralinear points $a,b,c$ and any contralinear points $d,e,f$
such that $\mu(\tricell abc) = \mu(\tricell def)$.

\ind By theorem~4.44(i) choose the line $l \liesin abc$ such that
$l \perp_a ab$,

\ind and choose a point $c_0 \from l$ such that $\seg a{c_0} \cong
\height(c,ab)$;

\ind then $a \apart c_0$ and $\angle{c_0}ab$ is right,

\ind so by theorem~4.37(xv) the points $c_0,a,b$ are contralinear,

\ind and by theorem~4.70(iv) $\pi_{ab}(c_0) = a$, so $\height(c_0,ab) = \seg
a{c_0} \cong \height(c,ab)$.

\ind Similarly choose the line $m \liesin def$ such that $m \perp_d de$,

\ind and choose a point $f_0 \from m$ such that $\seg d{f_0} \cong
\height(f,de)$;

\ind then $d \apart f_0$ and $\angle{f_0}de$ is right,

\ind so by theorem~4.37(xv) the points $f_0,d,e$ are contralinear,

\ind and by theorem~4.70(iv) $\pi_{de}(f_0) = d$, so $\height(f_0,de) = \seg
d{f_0} \cong \height(f,de)$.

\ind Then $\mu(\tricell ab{c_0}) = \mu(\tricell abc)
= \mu(\tricell def) = \mu(\tricell de{f_0})$,

\ind so
$$\eqqalign\quad{
(\tricell abc) &\samecontent (\tricell ab{c_0}) &\text{by theorem~5.65} \cr
&\samecontent (\tricell de{f_0}) &\text{by $(*)$} \cr
&\samecontent (\tricell def) &\text{by theorem~5.65.} \cr
}$$

This shows that $\forall^\text{cl} a,b,c\ \forall^\text{cl} d,e,f\ (\mu(\tricell
abc) = \mu(\tricell def) \imp (\tricell abc) \samecontent (\tricell def))$. \qed
}

\defn Define the \i{measure} of a quadrilateral cell $\quadcell abcd$ (relative
to the unit $U$),
$$ \mu(\quadcell abcd) = \mu(\tricell abd)+\mu(\tricell bcd) =
\mu(\tricell abc) + \mu(\tricell acd). $$
(Note that any three of the points $a,b,c,d$ are contralinear.)

\theorem 5.68. For any quadrilateral cell $\quadcell abcd$ in any plane,

\item{(i)} the two formulae for $\mu(\quadcell abcd)$ are equal,

\item{(ii)} $\vec ab = \vec dc \imp \mu(\quadcell abcd) = M^{\seg ab}_U
M^{\sep(ab,cd)}_U = M^{\seg bc}_U M^{\sep(bc,da)}_U = M^{\seg cd}_U
M^{\sep(cd,ab)}_U = M^{\seg da}_U M^{\sep(da,bc)}_U$.

\indentedlayout{

\proof

Consider any quadrilateral cell $\quadcell abcd$ in a plane $P$.

\ind (i)

\ind Then $a \simapart_{bd,P} c$ and $b \simapart_{ac,P} d$,

\ind so $a,c \out bd$ and $b,d \out ac$.

\ind Choose a point $e$ such that $\B(a,e,c)$ and $\B(b,e,d)$.

\ind Then by theorem~5.66(ii)
$$ \mu(\tricell abd) + \mu(\tricell bcd)
= \mu(\tricell abe) + \mu(\tricell dae) + \mu(\tricell bce) + \mu(\tricell cde)
= \mu(\tricell abc) + \mu(\tricell acd). $$

\ind Thus the two formulae for $\mu(\quadcell abcd)$ are equal.

\medbreak

\ind (ii)

\ind Suppose $\vec ab = \vec dc$.

\iind Then by theorem~3.27(viii) $\vec ad = \vec bc$,

\iind so by theorem~3.25(x) $\vec ab =_2 \vec dc$ and $\vec ad =_2 \vec bc$,

\iind so by theorem~3.24(vii) $ab \preparallel cd$ and $da \preparallel bc$,

\iind so by theorem~5.16(iii) $\sep(ab,cd) \cong \sep(cd,ab)$ and $\sep(da,bc)
\cong \sep(bc,da)$.

\iind These separations are positive since $a \out cd$ and $d \out bc$.

\iind Also by theorem~5.27(iii) $\seg ab \cong \seg cd$ and $\seg da \cong \seg
bc$.

\iind Then
$$\eqalign{
\mu(\quadcell abcd) &\equiv \mu(\tricell abd)+\mu(\tricell bcd) \cr
&\equiv \medrat{\tfrac12} M^{\seg ab}_U M^{\height(d,ab)}_U
+ \medrat{\tfrac12} M^{\seg cd}_U M^{\height(b,cd)}_U \cr
&\equiv \medrat{\tfrac12} M^{\seg ab}_U M^{\sep(cd,ab)}_U
+ \medrat{\tfrac12} M^{\seg cd}_U M^{\sep(ab,cd)}_U \cr
&= \medrat{\tfrac12} M^{\seg ab}_U M^{\sep(ab,cd)}_U
+ \medrat{\tfrac12} M^{\seg ab}_U M^{\sep(ab,cd)}_U \cr
&= \bigl( \medrat{\tfrac12}+ \medrat{\tfrac12} \bigr) M^{\seg ab}_U
M^{\sep(ab,cd)}_U \cr
&= \medrat1 M^{\seg ab}_U M^{\sep(ab,cd)}_U \cr
&= M^{\seg ab}_U M^{\sep(ab,cd)}_U \cr
&= M^{\seg cd}_U M^{\sep(cd,ab)}_U.
}$$

\iind Similarly, by cyclically permuting $a \mapsto b \mapsto c \mapsto d
\mapsto a$,
$$ \mu(\quadcell abcd) = \mu(\tricell bca)+\mu(\tricell cda)
= M^{\seg bc}_U M^{\sep(bc,da)}_U
= M^{\seg da}_U M^{\sep(da,bc)}_U. $$

\ind This shows that $\vec ab = \vec dc \imp \mu(\quadcell abcd) = M^{\seg
ab}_U M^{\sep(ab,cd)}_U = M^{\seg bc}_U M^{\sep(bc,da)}_U = M^{\seg cd}_U
M^{\sep(cd,ab)}_U = M^{\seg da}_U M^{\sep(da,bc)}_U.$

This proves the theorem. \qed }

\theorem 5.69. For any points $a,b,c,d,e$ in a plane,

\item{(i)} if $\B(a,c,d)$ and $\B(a,b,e)$ and $a,b,c$ are contralinear and
$\quadcell bcde$ is a quadrilateral cell then $\mu(\tricell abc) + \mu(\quadcell
bcde) = \mu(\tricell ade)$,

\item{(ii)} if $\B(a,b,e)$ and $a,b,c$ are contralinear and $\quadcell acde$
is a quadrilateral cell then $\mu(\tricell abc) + \mu(\quadcell bcde) =
\mu(\quadcell acde)$.

\indentedlayout{

\proof

Consider any plane $P$ and any points $a,b,c,d,e \from P$.

\ind (i)

\ind Suppose $\B(a,c,d)$ and $\B(a,b,e)$ and $a,b,c$ are contralinear and
$\quadcell bcde$ is a quadrilateral cell.

\iind Then $c \out ab = ae$, so $e \out ac = ad$,

\iind so
$$\eqqalign\quad{
\mu(\tricell abc) + \mu(\quadcell bcde)
&= \mu(\tricell abc) + \mu(\tricell bce) + \mu(\tricell cde) &\cr
&= \mu(\tricell aec) + \mu(\tricell cde) &\text{by theorem~5.66(iii)} \cr
&= \mu(\quadcell ade) &\text{by theorem~5.66(iii).}\cr
}$$

\ind This proves part~(i).

\medbreak

\ind (ii)

\ind Suppose $\B(a,b,e)$ and $a,b,c$ are contralinear and $\quadcell acde$
is a quadrilateral cell.

\iind Then by theorem~2.95(i) $\quadcell bcde$ is a quadrilateral cell,

\iind so
$$\eqqalign\quad{
\mu(\tricell abc) + \mu(\quadcell bcde)
&= \mu(\tricell abc) + \mu(\tricell bec) + \mu(\tricell ecd) &\cr
&= \mu(\tricell aec) + \mu(\tricell ecd) &\text{by theorem~5.66(iii)} \cr
&= \mu(\quadcell acde). &\cr
}$$

\ind This proves part~(ii).

This proves the theorem. \qed }

\bigbreak\f
Next we want to define the measure of a pointed cell $C$, with vertices
$b_0,\ldots b_{n-1}$. By theorem~2.96 $C$ equals a union of disjoint triangular
cells $T_{i+1}, T_{i+2}, \ldots T_{i-2}$, where $T_j \equiv
\tricell{b_i}{b_j}{b_{j+1}}$; so we shall define $\mu(C) \equiv \mu(T_{i+1}) +
\mu(T_{i+2}) + \cdots + \mu(T_{i-2})$. However, we must show that this sum is
independent of the choice of $i$.

Recall the ordering on indices in $\Z_n$ and the properties of the \ic{ordered}
predicate: see theorem~2.81.

\theorem 5.70. For any pointed cell $C$, with vertices $b_0,\ldots b_{n-1}$,
and any unequal $i,k:\Z_n$, defining the triangular cells $T_j \equiv
\tricell{b_i}{b_j}{b_{j+1}}$ for all $j$ such that $i \ne j,j+1$, and triangular
cells $T'_l \equiv \tricell{b_k}{b_l}{b_{l+1}}$ for all $l$ such that $k \ne
l,l+1$, as in theorem~2.96,

\item{(i)} $\forall j\ (i \ne j,j+1 \and \ordered(i,k,j) \imp
\mu(T_j) = \sum_{l=j}^{<i} \mu(T_j \cap T'_l))$,

\item{(ii)} $\forall j\ (i \ne j,j+1 \and j=k \imp
\mu(T_j) = \sum_{l=j+1}^{<i} \mu(T_j \cap T'_l))$

\item{(iii)} $\forall j\ (i \ne j,j+1 \and \ordered(i,j+1,k) \imp
\mu(T_j) = \sum_{l=i}^{<j+1} \mu(T_j \cap T'_l))$,

\item{(iv)} $\forall j\ (i \ne j,j+1 \and j+1=k \imp
\mu(T_j) = \sum_{l=i}^{<j} \mu(T_j \cap T'_l))$

\medskip\f
(where the notation $\sum_{l=j}^{<i}$ means a sum over all $l:\closeopen{j,i}$:
see before theorem~2.97).

\indentedlayout{

\proof

Consider any pointed cell $C$, with vertices $b_0,\ldots b_{n-1}$, and any
unequal $i,k:\Z_n$, and triangular cells as above.

\ind For all $j,l:\Z_n$ such that $\wordered(i,k,j,l)$, define points
$d_{ij}^{kl}$ (abbreviated to $d_j^l$) as in theorem~2.99. Recall that $b_ib_j
\meets_{d_j^l} b_kb_l$.

\ind (i)

\ind Consider any $j$ such that $i \ne j,j+1$ and $\ordered(i,k,j)$.

\iind Now $\ordered(j,i,k)$, i.e., $0 < i-j < k-j$,

\iind so $i-(j+1) < k-(j+1)$.~(1)

\iind Consider any $r:\closeopen{j+1,i}$.

\iiind Since $i \ne j$, we have $r-(j+1) < i-(j+1) < n-1$, so $r-j < i-j$,

\iiind so $r-j < i-j < k-j$ and $r-(j+1) < i-(j+1) < k-(j+1)$,

\iiind so $\wordered(i,k,j,r)$ and $\wordered(i,k,j+1,r)$,

\iiind so $d_j^r,d_{j+1}^r$ exist.

\iiind Since $i \ne k,r$ theorem~2.99(iv) gives $d_j^r \apart d_{j+1}^r$,

\iiind so $b_i \out b_kb_r = d_j^rd_{j+1}^r$.

\iind This shows that
$\forall r:\closeopen{j+1,i}\ b_i \out d_j^rd_{j+1}^r$.~(2)

\iind Define an inductive hypothesis $P_r$, for $r:\closeopen{j+1,i}$, as
$$ \mu(\tricell{b_i}{d_j^r}{d_{j+1}^r}) = \sum_{l=r}^{<i} \mu(T_j \cap T'_l). $$

\iind Note that, by (2), $\tricell{b_i}{d_j^r}{d_{j+1}^r}$ is a triangular cell.

\iind Since $\ordered(i,k,j)$ and $j+1 \ne i$ we have
$0 < k-i < j-i < n-1 = (i-1)-i$,

\iind so $\ordered(i,k,j,i-1)$,

\iind so by theorem~2.100(iii) $\mu(\tricell{b_i}{d_j^{i-1}}{d_{j+1}^{i-1}}) =
\mu(T_j \cap T'_{i-1})$, which is $P_{i-1}$.

\iind Consider any $r:\closeopen{j+1,i-1}$ such that $P_{r+1}$ holds.

\iiind Then $r-(j+1) < (i-1)-(j+1)$,

\iiind so, since $i \ne j$, this gives $0 < r-j < i-(j+1) < i-j$,

\iiind so $0 < r-j < (r+1)-j < i-j < k-j$,

\iiind i.e., $\ordered(j,r,r+1,i,k)$, so $\ordered(i,k,j,r,r+1)$,

\iiind so by theorem~2.100(i) $T_j \cap T'_r =
\quadcell{d_{j+1}^r}{d_j^r}{d_j^{r+1}}{d_{j+1}^{r+1}}$.

\iiind Also $0 < (j+1)-j \le r-j < (r+1)-j < i-j < k-j$,

\iiind so $\ordered(j,j+1,r+1,i,k)$, so $\ordered(i,k,j,j+1,r+1)$,

\iiind so $\ordered(i,k,j,r+1)$ and $\ordered(i,k,j+1,r+1)$,

\iiind so by theorem~2.99(vi) $\B(b_i,d_j^{r+1},d_j^r)$
and $\B(b_i,d_{j+1}^{r+1},d_{j+1}^r)$.

\iiind Also $(r+1)-(j+1) < i-(j+1)$, i.e., $r+1:\closeopen{j+1,i}$,

\iiind so by (2) $b_i,d_j^{r+1},d_{j+1}^{r+1}$ are contralinear.

\iiind So
$$\eqqalign\quad{
&\mu(\tricell{b_i}{d_j^r}{d_{j+1}^r}) &\cr
&= \mu(\quadcell{d_{j+1}^r}{d_j^r}{d_j^{r+1}}{d_{j+1}^{r+1}}) +
\mu(\tricell{b_i}{d_j^{r+1}}{d_{j+1}^{r+1}})
&\text{by theorem~5.69(i)} \cr
&= \mu(T_j \cap T'_r) + \sum_{l=r+1}^{<i} \mu(T_j \cap T'_l)
&\text{by $P_{r+1}$} \cr
&= \sum_{l=r}^{<i} \mu(T_j \cap T'_l),
& \cr
}$$

\iiind which proves $P_r$.

\iind This shows that $\forall r:\closeopen{j+1,i-1}\ (P_{r+1} \imp P_r)$.

\iind Hence by induction $P_{j+1}$ holds.

\iind Since $\ordered(i,k,j)$ and $i \ne j+1$ we have $0 < k-i < j-i <
(j+1)-i$, i.e., $\ordered(i,k,j,j+1)$,

\iind so, since $d_j^j = b_j$, theorem~2.99(vi) gives
$\B(b_i,d_j^{j+1},b_j)$,

\iind and $b_i \out b_j b_{j+1}$,

\iind so
$$\eqqalign\quad{
\mu(T_j) &= \mu(\tricell{b_i}{b_j}{b_{j+1}})
= \mu(\tricell{b_i}{b_j}{d_{j+1}^{j+1}})
&\text{since $d_{j+1}^{j+1} = b_{j+1}$} \cr
&= \mu(\tricell{b_j}{b_{j+1}}{d_j^{j+1}})
+ \mu(\tricell{b_i}{d_j^{j+1}}{d_{j+1}^{j+1}})
&\text{by theorem~5.66(ii)} \cr
&= \mu(T_j \cap T'_j)
+ \sum_{l=j+1}^{<i} \mu(T_j \cap T'_l)
&\text{by theorem~2.100(ii) and $P_{j+1}$} \cr
&= \sum_{l=j}^{<i}
\mu(T_j \cap T'_l). &\cr
}$$

\ind This shows that $\forall j\ (i \ne j,j+1 \and \ordered(i,k,j) \imp
\mu(T_j) = \sum_{l=j}^{<i} \mu(T_j \cap T'_l))$.

\medbreak

\ind (ii)

\ind Consider the case where $i \ne j,j+1$ and $j = k$.

\iind Consider any $r:\closeopen{j+1,i}$.

\iiind Then $r-(j+1) < i-(j+1)$.

\iiind Also, since $i \ne j = k$, we have $i-(j+1) < n-1 = k-(j+1)$.

\iiind Thus $r-(j+1) < i-(j+1) < k-(j+1)$,

\iiind so $\wordered(i,k,j+1,r)$,

\iiind so $d_{j+1}^r$ exists.

\iiind Since $i \ne k,r$ theorem~2.99(vii) gives $d_{j+1}^r \sim_{b_i} b_{j+1}$,

\iiind so $b_j \out b_ib_{j+1} = b_id_{j+1}^r$.

\iind This shows that $\forall r:\closeopen{j+1,i}\ b_j \out b_id_{j+1}^r$.~(3)

\iind Define an inductive hypothesis $P_r$, for $r:\closeopen{j+1,i}$, as
$$ \mu(\tricell{b_i}{b_j}{d_{j+1}^r}) =
\sum_{l=r}^{<i} \mu(T_j \cap T'_l). $$

\iind Note that by (3) $\tricell{b_i}{b_j}{d_{j+1}^r}$ is a triangular cell.

\iind Now $d_{j+1}^i = b_i$,

\iind Since $j=k$ and $i \ne j,j+1$ we have $0 < k-i < n-1 = (i-1)-i$,

\iind so $\ordered(i,k,i-1)$,

\iind so by theorem~2.100(iv) $\mu(\tricell{b_i}{b_j}{d_{j+1}^{i-1}}) =
\mu(\tricell{b_k}{d_{j+1}^{i-1}}{d_{j+1}^i}) = \mu(T_j \cap T'_{i-1})$,

\iind which gives $P_{i-1}$.

\iind Consider any $r:\closeopen{j+1,i-1}$ such that $P_{r+1}$
holds.

\iiind Then $r-(j+1) < (i-1)-(j+1)$,

\iiind so since $i \ne j,j+1$ this gives $0 < r-j < (i-1)-j < i-j$,~(4)

\iiind i.e., $\ordered(j,r,i)$, so $\ordered(i,k,r)$,

\iiind so by theorem~2.100(iv) $T_j \cap T'_r
= \tricell{b_k}{d_{j+1}^r}{d_{j+1}^{r+1}} =
\tricell{b_j}{d_{j+1}^r}{d_{j+1}^{r+1}}$.

\iiind Also, rewriting (4), $0 < (r+1)-(j+1) < i-(j+1) < i-j \le n-1 =
k-(j+1)$,

\iiind so $\ordered(j+1,r+1,i,k)$, so $\ordered(i,k,j+1,r+1)$,

\iiind so by theorem~2.99(vi) $\B(b_i,d_{j+1}^{r+1},d_{j+1}^r)$.

\iiind Thus
$$\hskip-20pt\eqqalign\ {
\mu(\tricell{b_i}{b_j}{d_{j+1}^r})
&= \mu(\tricell{b_j}{d_{j+1}^r}{d_{j+1}^{r+1}}) +
\mu(\tricell{b_i}{b_j}{d_{j+1}^{r+1}})
&\text{by theorem~5.66(iii) and (3)} \cr
&= \mu(T_j \cap T'_r) + \sum_{l=r+1}^{<i} \mu(T_j \cap T'_l)
&\text{by $P_{r+1}$} \cr
&= \sum_{l=r}^{<i} \mu(T_j \cap T'_l), &\cr
}$$

\iiind which proves $P_r$.

\iind This shows that $\forall r:\closeopen{j+1,i-1}\ (P_{r+1} \imp P_r)$.

\iind Hence by induction $P_{j+1}$ holds,

\iind so
$$ \mu(T_j)
= \mu(\tricell{b_i}{b_j}{b_{j+1}})
= \mu(\tricell{b_i}{b_j}{d_{j+1}^{j+1}})
= \sum_{l=j+1}^{<i} \mu(T_j \cap T'_l). $$

\ind This shows that $\forall j\ (j=k \imp
\mu(T_j) = \sum_{l=j+1}^{<i} \mu(T_j \cap T'_l))$.

\medbreak

\ind (iii,iv) are just like (i,ii), respectively, with the order $<$ reversed
and swapping $j \leftrightarrow j+1$ and $l \leftrightarrow l+1$ (note that
$T_j$ and $T'_l$ do not change since they are $\tricell{b_i}{b_j}{b_{j+1}}$ and
$\tricell{b_k}{b_l}{b_{l+1}}$) .

This proves the theorem. \qed }

\theorem 5.71. For any pointed cell $C$, with vertices $b_0,\ldots b_{n-1}$,
and any unequal $i,k:\Z_n$, defining the triangular cells $T_j \equiv
\tricell{b_i}{b_j}{b_{j+1}}$ for all $j$ such that $i \ne j,j+1$, and triangular
cells $T'_l \equiv \tricell{b_k}{b_l}{b_{l+1}}$ for all $l$ such that $k \ne
l,l+1$, as in theorem~2.96,
$$ \sum_{j=i+1}^{<i-1} \mu(T_j)
= \sum_{(j,l):I(i,k)} \mu(T_j \cap T'_l)
= \sum_{l=k+1}^{<k-1} \mu(T'_l) $$
where $I(i,k) = \comp{(j,l)}{{k-i \le j-i < l-i} \OR {k-i < j-i = l-i < l+1-i}
\OR {i-k \le l-k < j-k} \OR {i-k < l-k = j-k < j+1-k}}$.

\indentedlayout{

\def\st{\,\mid\,}

\proof

Consider any pointed cell $C$, with vertices $b_0,\ldots b_{n-1}$, and any
unequal $i,k:\Z_n$, and triangular cells as above.

\ind Consider any $j:\closeopen{i+1,i-1}$, i.e., any $j$ such that $i \ne
j,j+1$.

\iind Then $0 < j-i < j+1-i$,

\iind so $0 < k-i < j-i \OR k=j \OR k=j+1 \OR j-i < j+1-i < k-i$.

\iind I shall show that, in each of these four cases, $\mu(T_j) =
\sum_{l \st (j,l):I(i,k)} \mu(T_j \cap T'_l)$,
where the sum is over all $l$ such that $(j,l):I(i,k)$.

\iind Suppose $0 < k-i < j-i$.

\iiind Then $\ordered(i,k,j)$,

\iiind so $\ordered(k,j,i)$, i.e., $0 < j-k < i-k$.

\iiind Consider any $l$.

\iiiind (We examine each disjunct in the definition of $I(i,k)$ in turn.)

\iiiind First,
$$\eqqalign\quad{
k-i \le j-i < l-i
&\iff j-i < l-i &\cr
&\iff 0< j+1-i \le l-i &\text{by theorem~2.81(v)}\cr
&\iff l:\closeopen{j+1,i}. &\cr
}$$

\iiiind Secondly,
$$\eqqalign{}{
k-i < j-i = l-i < l+1-i
&\iff j=l \and l+1 \ne i &\cr
&\iff j=l &\text{since $i \ne j+1$.}\cr
}$$

\iiiind Thirdly, $i-k \le l-k < j-k$ is false in this case.

\iiiind Fourthly, $i-k < l-k = j-k < j+1-k$ is similarly false.

\iiiind Combining the four disjuncts gives $(j,l):I(i,k) \iff
l:\closeopen{j+1,i} \OR j=l \iff l:\closeopen{j,i}$.

\iiind This shows that $\forall l\ ((j,l):I(i,k) \iff l:\closeopen{j,i})$.

\iiind So by theorem~5.70(i) $\mu(T_j) = \sum_{l=j}^{<i} \mu(T_j \cap T'_l)
= \sum_{l \st (j,l):I(i,k)} \mu(T_j \cap T'_l)$.

\iind This shows that $0 < k-i < j-i \imp \mu(T_j) =
\sum_{l \st (j,l):I(i,k)} \mu(T_j \cap T'_l)$.

\iind Suppose $k=j$.

\iiind Consider any $l$.

\iiiind (Again we consider each disjunct in the definition of $I(i,k)$.)

\iiiind First, as in the previous case,
$$\eqqalign\quad{
k-i \le j-i < l-i
&\iff j-i < l-i &\cr
&\iff 0 < j+1-i \le l-i &\text{by theorem~2.81(v)}\cr
&\iff l:\closeopen{j+1,i}. &\cr
}$$

\iiiind Secondly, $k-i < j-i = l-i < l+1-i$ is impossible since $k=j$.

\iiiind Thirdly, $i-k \le l-k < j-k$ is impossible since $j-k=0$.

\iiiind Fourthly, $i-k < l-k = j-k < j+1-k$ is also impossible since $j-k=0$.

\iiiind Combining the four disjuncts gives $(j,l):I(i,k) \iff
l:\closeopen{j+1,i}$.

\iiind This shows that $\forall l\ ((j,l):I(i,k) \iff l:\closeopen{j+1,i})$,

\iiind so by theorem~5.70(ii) $\mu(T_j) = \sum_{l=j+1}^{<i} \mu(T_j \cap T'_l)
= \sum_{l \st (j,l):I(i,k)} \mu(T_j \cap T'_l)$.

\iind This shows that $k=j \imp \mu(T_j) =
\sum_{l \st (j,l):I(i,k)} \mu(T_j \cap T'_l)$.

\iind Suppose $k=j+1$.

\iiind Then $j-i < k-i$.

\iiind Consider any $l$.

\iiiind First, $k-i \le j-i < l-i$ is false.

\iiiind Secondly, $k-i < j-i = l-i < l+1-i$ is likewise false.

\iiiind Thirdly,
$$\eqqalign\quad{
i-k \le l-k < j-k
\iff& l-i < j-i < k-i &\cr&\text{by theorem~2.81(ii), subtracting $i-k$}&\cr
\iff& l-i < j-i &\cr
\iff& l:\closeopen{i,j}. &\cr
}$$

\iiiind Fourthly, $i-k < l-k = j-k < j+1-k$ is false, since $j+1-k = 0$.

\iiiind Combining the four disjuncts gives $(j,l):I(i,k) \iff
l:\closeopen{i,j}$.

\iiind This shows that $\forall l\ ((j,l):I(i,k) \iff l:\closeopen{i,j})$,

\iiind so by theorem~5.70(iv) $\mu(T_j) = \sum_{l=i}^{<j} \mu(T_j \cap T'_l)
= \sum_{l \st (j,l):I(i,k)} \mu(T_j \cap T'_l)$.

\iind This shows that $k=j+1 \imp \mu(T_j) =
\sum_{l \st (j,l):I(i,k)} \mu(T_j \cap T'_l)$.

\iind Suppose $j-i < j+1-i < k-i$.

\iiind Then $\ordered(i,j,j+1,k)$,

\iiind so $\ordered(k,i,j,j+1)$, i.e., $0 < i-k < j-k < j+1-k$.

\iiind Consider any $l$.

\iiiind First, $k-i \le j-i < l-i$ is false.

\iiiind Secondly, $k-i < j-i = l-i < l+1-i$ is likewise false.

\iiiind Thirdly, as in the previous case,
$$\eqqalign\quad{
i-k \le l-k < j-k
\iff& l-i < j-i < k-i &\cr&\text{by theorem~2.81(ii), subtracting $i-k$}&\cr
\iff& l-i < j-i &\cr
\iff& l:\closeopen{i,j}. &\cr
}$$

\iiiind Fourthly,
$$\eqqalign\quad{
i-k < l-k = j-k < j+1-k
&\iff l=j. &\cr
}$$

\iiiind Combining the four disjuncts gives $(j,l):I(i,k) \iff l:\closeopen{i,j}
\OR l=j \iff l:\closeopen{i,j+1}$.

\iiind This shows that $\forall l\ ((j,l):I(i,k) \iff l:\closeopen{i,j+1})$,

\iiind so by theorem~5.70(iii) $\mu(T_j) = \sum_{l=i}^{<j+1} \mu(T_j \cap T'_l)
= \sum_{l \st (j,l):I(i,k)} \mu(T_j \cap T'_l)$.

\iind This shows that $j-i < (j+1)-i < k-i \imp \mu(T_j) = \sum_{l \st
(j,l):I(i,k)} \mu(T_j \cap T'_l)$.

\iind Thus in all four cases $\mu(T_j) = \sum_{l \st (j,l):I(i,k)} \mu(T_j \cap
T'_l)$.

\ind This shows that $\forall j:\closeopen{i+1,i-1}\ \mu(T_j) =
\sum_{l \st (j,l):I(i,k)} \mu(T_j \cap T'_l)$.

\ind Summing over $j$ gives $\sum_{j=i+1}^{<i-1} \mu(T_j) = \sum_{(j,l):I(i,k)}
\mu(T_j \cap T'_l)$.

\ind Similarly (swapping $i \leftrightarrow k$ and $j \leftrightarrow l$) we
show $\sum_{l=k+1}^{<k-1} \mu(T'_l) = \sum_{(l,j):I(k,i)} \mu(T'_l \cap T_j)$.

\ind By the symmetry in the definition of $I(i,k)$ this last expression equals
$\sum_{(j,l):I(i,k)} \mu(T_j \cap T'_l)$.

\ind Thus $\sum_{j=i+1}^{<i-1} \mu(T_j)
= \sum_{(j,l):I(i,k)} \mu(T_j \cap T'_l) = \sum_{(l,j):I(k,i)} \mu(T'_l \cap
T_j) = \sum_{l=k+1}^{<k-1} \mu(T'_l)$.

This proves the theorem. \qed }

\defn For any pointed cell $C$, with vertices $b_0,\ldots b_{n-1}$, the
\i{measure} of $C$ (relative to a unit) is defined as
$$ \mu(C) \equiv \sum_{j=i+1}^{<i-1} \mu(\tricell{b_i}{b_j}{b_{j+1}}) $$
for an arbitrary $i:\Z_n$. (By the previous theorem the choice of $i$ makes no
difference, up to equality.)

\theorem 5.72. For any pointed cells $C,D$ in a plane,

\item{(i)} $C = D \imp \mu(C) = \mu(D)$

\item{(ii)} $C \cong D \imp \mu(C) = \mu(D)$.

\indentedlayout{

\proof

Consider any pointed cells $C,D$ in a plane $P$, where $C$ has vertices
$b_0,\ldots b_{m-1}$ and $D$ has vertices $c_0,\ldots c_{n-1}$.

\ind (i)

\ind Suppose $C = D$.

\iind By theorem~2.84, $m = n$ and $\exists k\ \forall i\ b_i = c_{k+i} \, \OR
\, \exists k\ \forall i\ b_i = c_{k+1-i}$.

\iind Suppose $\exists k\ \forall i\ b_i =
c_{k+i}$.

\iiind Choose such a $k$.

\iiind By theorem~5.66(ii) $\mu(C)
= \sum_{j=1}^{<-1} \mu(\tricell{b_0}{b_j}{b_{j+1}}) = \sum_{j=1}^{<-1}
\mu(\tricell{c_k}{c_{k+j}}{c_{k+j+1}}) = \sum_{l=k+1}^{<k-1}
\mu(\tricell{c_k}{c_l}{c_{l+1}}) = \mu(D)$.

\iind This shows that $\exists k\ \forall
i\ b_i = c_{k+i} \imp \mu(C) = \mu(D)$.

\iind Similarly $\exists k\ \forall
i\ b_i = c_{k+1-i} \imp \mu(C) = \mu(D)$.

\iind Thus in both cases $\mu(C) = \mu(D)$.

\ind This shows that $C = D \imp \mu(C) = \mu(D)$.

\medbreak

\ind (ii)

\ind Suppose $C \cong D$.

\iind Choose contralinear points $a,b,c\from P$ and contralinear points
$a',b',c'\from P$ such that $\triangle abc \cong \triangle{a'}{b'}{c'}$ and
$T(C,D)$, where $T \equiv T_{abc}^{a'b'c'}$.

\iind Then $m = n$ and $T(b_0b_1,c_0c_1),\ldots T(b_{n-1}b_0,c_{n-1}c_0)$ and
$T(b_0,c_0),\ldots T(b_{n-1},c_{n-1})$.

\iind Choose $i:\Z_n$.

\iind For each $j:\Z_n$ such that $i \ne j,j+1$, theorem~4.87(vi) gives
$\seg{b_i}{b_j} \cong \seg{c_i}{c_j}$ and $\seg{b_j}{b_{j+1}} \cong
\seg{c_j}{c_{j+1}}$ and $\seg{b_{j+1}}{b_i} \cong \seg{c_{j+1}}{c_i}$, i.e.,
$\triangle{b_i}{b_j}{b_{j+1}} \cong \triangle{c_i}{c_j}{c_{j+1}}$, so by
theorem~5.66(ii) $\mu(\tricell{b_i}{b_j}{b_{j+1}}) =
\mu(\tricell{c_i}{c_j}{c_{j+1}})$.

\iind Hence $\mu(C) = \sum_{j=i+1}^{<i-1} \mu(\tricell{b_i}{b_j}{b_{j+1}})
= \sum_{j=i+1}^{<i-1} \mu(\tricell{c_i}{c_j}{c_{j+1}}) = \mu(D)$.

\ind This shows that $C \cong D \imp \mu(C) = \mu(D)$.

This proves the theorem. \qed }

\theorem 5.73. For any pointed cell $C$, with vertices $b_0,\ldots b_{n-1}$,
and any $i,j:\Z_n$ such that $i \ne j-1,j,j+1$, define a pointed cell $C_1$ with
vertices $b_i,b_{i+1},\ldots b_j$ and a pointed cell $C_2$ with vertices
$b_j,b_{j+1},\ldots b_i$ (as in theorem~2.101). Then
$$ \mu(C) = \mu(C_1) + \mu(C_2). $$

\indentedlayout{

\proof

Consider any pointed cell $C$, with $i,j$, and pointed cells $C_1,C_2$, as
stated.

\ind For all $k:\Z_n$ such that $i \ne k,k+1$, define the triangular cell
$T_k \equiv \tricell{b_i}{b_k}{b_{k+1}}$.

\ind Then
$$ \mu(C) = \sum_{k=i+1}^{<i-1} \mu(T_k)
= \sum_{k=i+1}^{<j} \mu(T_k) + \sum_{k=j}^{<i-1} \mu(T_k)
= \mu(C_1) + \mu(C_2). $$

This proves the theorem. \qed }

\theorem 5.74. For any pointed cell $C$, with vertices
$b_0,\ldots \allowbreak b_{n-1}$, and any $i,j:\Z_n$ with $i \ne j,j+1$, and any
point $c$ such that $\B(b_j,c,b_{j+1})$, define a pointed cell $C_1$ with
vertices $c,b_i,b_{i+1},\ldots b_j$ and a pointed cell $C_2$ with vertices
$c,b_{j+1},\ldots b_i$ (as in theorem~2.102). Then
$$ \mu(C) = \mu(C_1) + \mu(C_2). $$

\indentedlayout{

\proof

Consider any pointed cells $C$, with $i,j$ and $c$ and pointed cells $C_1,C_2$,
as stated.

\ind For all $k:\Z_n$ such that $i \ne k,k+1$, define the triangular cell $T_k
\equiv \tricell{b_i}{b_k}{b_{k+1}}$.

\ind By theorem~2.96(ii)
$C_1 = (T_{i+1},T_{i+2},\ldots T_{j-1},\tricell{b_i}{b_j}c)$ and $C_2 =
(\tricell{b_i}c{b_{j+1}},T_{j+1},\ldots T_{i-2})$,

\ind so
$$\eqqalign{\kern-45pt}{
\mu(C_1) + \mu(C_2)
&= \sum_{k=i+1}^{<j} \mu(T_k) + \mu(\tricell{b_i}{b_j}c) +
\mu(\tricell{b_i}c{b_{j+1}}) + \sum_{k=j+1}^{<i-1} \mu(T_k) &\cr
&= \sum_{k=i+1}^{<j} \mu(T_k) + \mu(T_j)
+ \sum_{k=j+1}^{<i-1} \mu(T_k) &\text{by theorem~5.66(ii)}\cr
&= \sum_{k=i+1}^{<i-1} \mu(T_k)
= \mu(C). &\cr
}$$

This proves the theorem. \qed }

\theorem 5.75. Consider any pointed cell $C$, with vertices
$b_0,\ldots \allowbreak b_{n-1}$. For any unequal $i,j:\Z_n$, and any points
$c,d$ such that $\B(b_i,c,b_{i+1})$ and $\B(b_j,d,b_{j+1})$, define a pointed
cell $C_1$ with vertices $c,b_{i+1},b_{i+2},\ldots b_j,d$ and a pointed cell
$C_2$ with vertices $d,b_{j+1},b_{j+2},\ldots b_i,c$ (as in theorem~2.103). Then
$$ \mu(C) = \mu(C_1) + \mu(C_2). $$

\indentedlayout{

\proof

Consider any pointed cell $C$, with $i,j$ and $c,d$ and pointed cells $C_1,C_2$,
as stated.

\ind As in theorem~2.103, we have $i-j \ne 1 \OR i-j \ne -1$,

\ind i.e., $i \ne j+1 \OR j \ne i+1$.

\ind Suppose $i \ne j+1$.

\iind By theorem~2.102(i) $d,b_i,b_{i+1},\ldots b_j$ define a pointed cell,
$D_1$,

\iind and $d,b_{j+1},\ldots b_i$ define a pointed cell, $D_2$.

\iind Also $d \out b_ib_{i+1} = b_ic$, so there is a triangular cell
$T \equiv \tricell{b_i}cd$.

\iind Then
$$\eqqalign\quad{
\mu(C) &= \mu(D_1) + \mu_2(D_2) &\text{by theorem~5.74} \cr
&= \mu(C_1) + \mu(T) + \mu(D_2) &\text{by theorem~5.74} \cr
&= \mu(C_1) + \mu(C_2) &\text{by theorem~5.73.} \cr
}$$

\ind This shows that $i \ne j+1 \imp \mu(C) = \mu(C_1) + \mu(C_2)$.

\ind Similarly (swapping $i \leftrightarrow j$) we show $j \ne i+1 \imp
\mu(C) = \mu(C_1) + \mu(C_2)$.

\ind Thus in both cases $\mu(C) = \mu(C_1) + \mu(C_2)$.

This proves the theorem. \qed }

\defn For any discrete pointed polygon $U \equiv (C_1,\ldots C_m)$, the
\i{measure} of $U$ (relative to a unit) is defined as
$$ \mu(U) \equiv \sum_{i=1}^m \mu(C_i). $$

\theorem 5.76. For any discrete pointed polygons $U,V$ in a plane,

\item{(i)} $U \cong V \imp \mu(U) = \mu(V)$

\item{(ii)} $\disj(U,V) \imp \mu(U \cup V) = \mu(U) + \mu(V)$.

\indentedlayout{

\proof

Consider any discrete pointed polygons $U \equiv (C_1,\ldots C_m)$ and $V \equiv
(D_1,\ldots D_n)$ in a plane.

\ind (i)

\ind Suppose $U \cong V$.

\iind Then $m=n$ and $\bigwedge_{i=1}^n C_i \cong D_i$,

\iind so by theorem~5.72(ii)
$\mu(U) \equiv \sum_{i=1}^n \mu(C_i) = \sum_{i=1}^n \mu(D_i) \equiv \mu(V)$.

\ind This shows that $U \cong V \imp \mu(U) = \mu(V)$.

\medbreak

\ind (ii)

\ind Suppose $\disj(U,V)$.

\iind Now $U \cup V \equiv (C_1,\ldots C_m,D_1,\ldots D_n)$ is pointed, and by
theorem~2.88(v) it is discrete,

\iind so $\mu(U \cup V) \equiv \sum_{i=1}^m \mu(C_i) + \sum_{j=1}^n \mu(D_j) =
\mu(U) + \mu(V)$.

\ind This shows that $\disj(U,V) \imp \mu(U \cup V) = \mu(U) + \mu(V)$.

\smallskip

This proves the theorem. \qed }

\theorem 5.77. In any plane $P$,

\item{(i)} for any positive directed vector ratio $x$, $\forall^\text{cl}
a,a^*,e \from P\ \exists c\ (\B(a^*,a,c) \and x = \mu(\tricell ace))$,

\item{(ii)} for any pointed cell $C$ in $P$, $\forall^\text{cl} a,a^*,e \from
P\ \exists c\ (\B(a^*,a,c) \and \mu(C) = \mu(\tricell ace) \and (C) \samecontent
(\tricell ace))$,

\item{(iii)} for any discrete pointed polygon $U$ in $P$, $\forall^\text{cl}
a,a^*,e \from P\ \exists c\ (\B(a^*,a,c) \and \mu(U) = \mu(\tricell ace) \and U
\samecontent (\tricell ace))$,

\item{(iv)} for any discrete pointed polygons $U,V$ in $P$,
$\mu(U) = \mu(V) \imp U \samecontent V$

\item{(v)} for any discrete pointed polygons $U,V$ in $P$, $\mu(U) \le \mu(V)
\imp U \lesseqcontent V$

\item{(vi)} for any discrete pointed polygons $U,V$ in $P$, $\mu(U) < \mu(V)
\imp U \lesscontent V$.

\indentedlayout{

\proof

Consider any plane $P$.

\ind (i)

\ind Consider any positive directed vector ratio $x$ and any contralinear points
$a,a^*,e \from P$.

\iind Define a directed vector ratio $y \equiv \rat 2 \times x \times
M^U_{\height(e,aa^*)} > 0$, where $U$ is the unit line segment;

\iind then by theorem~5.42(ii) choose a positive line segment $C$ such that
$M^C_U = y$;

\iind then by axiom~4.2 choose a point $c$ such that $\B(a^*,a,c)$ and $C \cong
\seg ac$.

\iind Since $aa^* = ac$ this gives $\mu(\tricell ace) = \medrat{\frac12}
M^{\seg ac}_U M^{\height(e,aa^*)}_U = \medrat{\frac12} M^C_U
M^{\height(e,aa^*)}_U = \medrat{\frac12} \times y \times M^{\height(e,aa^*)}_U =
x$.

\iind Thus $\exists c\ (\B(a^*,a,c) \and x = \mu(\tricell ace))$.

\ind This shows that $\forall x > 0\ \forall^\text{cl} a,a^*,e \from
P\ \exists c\ (\B(a^*,a,c) \and x = \mu(\tricell ace))$.

\medbreak

\ind (ii)

\ind Consider any pointed cell $C$ in $P$ and any contralinear points
$a,a^*,e \from P$.

\iind $C$ has vertices $b_0,b_1,\ldots b_{n-1}$.

\iind Now $\mu(C) = \sum_{j=1}^{<n-1} \mu(T_j)$, where $T_j \equiv
\tricell{b_0}{b_j}{b_{j+1}}$ for all $j:\closeopen{1,n-1} \subseteq \Z_n$.

\iind Define an inductive hypothesis $P_r$, for $r:\closeopen{1,n-1}$, as
$\exists c\ (\B(a^*,a,c) \and \sum_{j=1}^{<r+1} \mu(T_j) = \mu(\tricell ace)
\and (T_1,\ldots T_r) \samecontent (\tricell ace))$.

\iind By part~(i) choose a point $c$ such that $\B(a^*,a,c)$ and $\mu(T_1)
= \mu(\tricell ace)$.

\iind Then by theorem~5.67 $(T_1) \samecontent (\tricell ace)$.

\iind Thus $\exists c\ (\B(a^*,a,c) \and \mu(T_1) = \mu(\tricell ace) \and
(T_1) \samecontent (\tricell ace))$,

\iind which is $P_1$.

\iind Now consider any $r:\closeopen{1,n-2}$ such that $P_r$ holds.

\iiind By $P_r$ choose a point $c$ such that $\B(a^*,a,c)$ and
$\sum_{j=1}^{<r+1} \mu(T_j) = \mu(\tricell ace)$ and $(T_1,\ldots T_r)
\samecontent (\tricell ace)$.

\iiind Note that $e \out a^*a = a^*c$, i.e., $c,a^*,e$ are contralinear,

\iiind so by part~(i) choose a point $c'$ such that $\B(a^*,c,c')$ and
$\mu(T_{r+1}) = \mu(\tricell c{c'}e)$.

\iiind Then $\B_4(a^*,a,c,c')$, so $\B(a,c,c')$ and $\B(a^*,a,c')$,

\iiind and
$$\eqqalign\quad{
\sum_{j=1}^{<r+2} \mu(T_j)
&= \mu(\tricell ace) + \mu(T_{r+1}) &\text{by $P_r$} \cr
&= \mu(\tricell ace) + \mu(\tricell c{c'}e) & \cr
&= \mu(\tricell a{c'}e) &\text{by theorem~5.66(iii).} \cr
}$$

\iiind Also, by theorem~5.67 $(T_{r+1}) \samecontent (\tricell c{c'}e)$.

\iiind By theorem~2.96(i) $\disc(T_1,\ldots T_r,T_{r+1})$, so
$\disj((T_1,\ldots T_r), (T_{r+1}))$.

\iiind By theorem~2.93(i) $\disj(\tricell ace, \tricell c{c'}e)$, so
$\disj((\tricell ace), (\tricell c{c'}e))$.

\iiind Hence
$$\eqqalign\quad{
(T_1,\ldots T_r,T_{r+1})
&\equiv (T_1,\ldots T_r) \cup (T_{r+1}) &\cr
&\samecontent (\tricell ace) \cup (\tricell c{c'}e)
&\text{by theorem~4.137(xiv)} \cr
&\equiv (\tricell ace, \tricell c{c'}e) &\cr
&= (\tricell a{c'}e) &\text{by theorem~2.93(i),} \cr
}$$

\iiind i.e., by theorem~4.137(i) $(T_1,\ldots T_r,T_{r+1}) \samecontent
(\tricell a{c'}e)$.

\iiind Thus $\exists c'\ (\B(a^*,a,c') \and \sum_{j=1}^{<r+2} \mu(T_j) =
\mu(\tricell a{c'}e) \and (T_1,\ldots T_r,T_{r+1}) \samecontent (\tricell
a{c'}e))$,

\iiind which is $P_{r+1}$.

\iind Thus shows that $\forall r:\closeopen{1,n-2}\ (P_r \imp P_{r+1})$.

\iind Thus by induction $P_{n-2}$ holds.

\iind This means $\exists c\ (\B(a^*,a,c) \and \sum_{j=1}^{<n-1} \mu(T_j) =
\mu(\tricell ace) \and (T_1,\ldots T_{n-2}) \samecontent (\tricell ace))$.

\iind Since $\mu(C) = \sum_{j=1}^{<n-1} \mu(T_j)$,

\iind and by theorem~2.96(ii) $(C) = (T_1,\ldots T_{n-2})$,

\iind this gives $\exists c\ (\B(a^*,a,c) \and \mu(C) = \mu(\tricell ace)
\and (C) \samecontent (\tricell ace))$.

\ind This proves part~(ii).

\medbreak

\ind (iii)

\ind Consider any discrete pointed polygon $U \equiv (C_1,\ldots C_m)$ in $P$
and any contralinear points $a,a^*,e \from P$.

\iind By definition $\mu(U) \equiv \sum_{i=1}^m \mu(C_i)$.

\iind Define an inductive hypothesis $P_r$, for $r:\set{1,\ldots m}$, as
$\exists c\ (\B(a^*,a,c) \and \sum_{i=1}^r \mu(C_i) = \mu(\tricell ace) \and
(C_1,\ldots C_r) \samecontent (\tricell ace))$.

\iind Exactly as in part~(ii), with $T_1,\ldots T_{n-2}$ replaced by
$C_1,\ldots C_m$, and using part~(ii) in place of part~(i) and theorem~5.67, we
show $P_m$,

\iind i.e., $\exists c\ (\B(a^*,a,c) \and \mu(U) = \mu(\tricell ace) \and U
\samecontent (\tricell ace))$.

\ind This proves part~(iii).

\medbreak

\ind Before going on we need a little lemma.

\ind Consider any line $l$ and any point $e \out l$.

\iind For any points $a,b,c,d\from l$ such that $a \apart b$ and $c
\apart d$,
$$\eqqalign{\kern-50pt}{
\mu(\tricell abe) < \mu(\tricell cde)
&\iff \medrat{\tfrac12} M^{\seg ab}_U M^{\height(e,l)}_U
< \medrat{\tfrac12} M^{\seg cd}_U M^{\height(e,l)}_U
& \cr
&\iff M^{\seg ab}_U < M^{\seg cd}_U &\cr
&\iff \seg ab \shorter \seg cd &\text{by theorem~5.43(iii)} \cr
}$$
where $U$ is the unit line segment.

\ind This shows that $\forall l\ \forall e\out l\ \forall^\# a,b\from l\
\forall^\# c,d\from l\ (\mu(\tricell abe) < \mu(\tricell cde) \iff
\seg ab \shorter \seg cd)$.

\ind Hence $\forall l\ \forall e\out l\ \forall^\# a,b\from l\
\forall^\# c,d\from l\ (\mu(\tricell abe) \le \mu(\tricell cde) \iff
\seg ab \shortereq \seg cd)$

\ind and $\forall l\ \forall e\out l\ \forall^\# a,b\from l\
\forall^\# c,d\from l\ (\mu(\tricell abe) = \mu(\tricell cde) \iff
\seg ab \cong \seg cd)$.

\medbreak

\ind (iv)

\ind Consider any discrete pointed polygons $U,V$ in $P$ such that $\mu(U) =
\mu(V)$.

\iind Choose contralinear points $a^*,a,e$ in $P$.

\iind By part~(iii) choose a point $c$ such that $\B(a^*,a,c)$ and $\mu(U) =
\mu(\tricell ace)$ and $U \samecontent (\tricell ace)$,

\iind and choose a point $d$ such that $\B(a^*,a,d)$ and $\mu(V) = \mu(\tricell
ade)$ and $V \samecontent (\tricell ade)$.

\iind Then $e \out a^*a = ac = ad$,

\iind and $\mu(\tricell ace) = \mu(U) = \mu(V) = \mu(\tricell ade)$,

\iind so by the above lemma $\seg ac \cong \seg ad$.

\iind But also $c \sim_a d$,

\iind so by theorem~4.3(iv) $c = d$,

\iind so by theorem~2.77 $\tricell ace = \tricell ade$,

\iind so $U \samecontent (\tricell ace) = (\tricell ade) \samecontent V$,

\iind i.e., by theorem~4.137(i,ix), $U \samecontent V$.

\ind This shows that, for any discrete pointed polygons $U,V$ in $P$,
$\mu(U) = \mu(V) \imp U \samecontent V$.

\medbreak

\ind (v)

\ind Consider any discrete pointed polygons $U,V$ in $P$ such that $\mu(U) \le
\mu(V)$.

\iind By theorem~2.107 $U$ and $V$ are bounded,

\iind Choose contralinear points $a^*,a,e$ in $P$.

\iind By part~(iii) choose a point $c$ such that $\B(a^*,a,c)$ and $\mu(U) =
\mu(\tricell ace)$ and $U \samecontent (\tricell ace)$,

\iind and choose a point $d$ such that $\B(a^*,a,d)$ and $\mu(V) = \mu(\tricell
ade)$ and $V \samecontent (\tricell ade)$.

\iind Then $e \out a^*a = ac = ad$,

\iind and $\mu(\tricell ace) = \mu(U) \le \mu(V) = \mu(\tricell ade)$,

\iind so by the above lemma $\seg ac \shortereq \seg ad$.

\iind But also $c \sim_a d$.

\iind Suppose $c \in \ext_P \tricell ade$.

\iiind Then by theorem~2.79(ii) $c \out \seg ad$,

\iiind so by theorem~2.40(vii) $\B(a,d,c) \OR \B(c,a,d)$.

\iiind But $\B(a,d,c)$ would imply by theorem~4.3(ii) $\seg ad \shorter \seg
ac$, which is not true;

\iiind and $\B(c,a,d)$ is incompatible with $c \sim_a d$.

\iiind So this is a contradiction.

\iind This shows that $c \notin \ext_P \tricell ade$.

\iind Moreover by theorem~2.82(v) $a,e \notin \ext_P \tricell ade$.

\iind Thus by theorem~2.76(ii) $\tricell ace \subseteq \tricell ade$,

\iind so by theorem~2.85(xiii) $(\tricell ace) \subseteq (\tricell ade)$,

\iind so by theorem~4.136(xiii) $(\tricell ace) \lesseqarea (\tricell ade)$,

\iind so by theorem~4.137(iii) $(\tricell ace) \lesseqcontent (\tricell ade)$.

\iind Thus we have $U \samecontent (\tricell ace) \lesseqcontent (\tricell
ade) \samecontent V$,

\iind so by theorem~4.137(v,ix) $U \lesseqcontent V$.

\ind This shows that, for any discrete pointed polygons $U,V$ in $P$, $\mu(U)
\le \mu(V) \imp {U \lesseqcontent V}$.

\medbreak

\ind (vi)

\ind Consider any discrete pointed polygons $U,V$ in $P$ such that $\mu(U) <
\mu(V)$.

\iind Choose contralinear points $a^*,a,e$ in $P$.

\iind By part~(iii) choose a point $c$ such that $\B(a^*,a,c)$ and $\mu(U) =
\mu(\tricell ace)$ and $U \samecontent (\tricell ace)$,

\iind and choose a point $d$ such that $\B(a^*,a,d)$ and $\mu(V) = \mu(\tricell
ade)$ and $V \samecontent (\tricell ade)$.

\iind Then $e \out a^*a = ac = ad$,

\iind and $\mu(\tricell ace) = \mu(U) < \mu(V) = \mu(\tricell ade)$,

\iind so by the above lemma $\seg ac \shorter \seg ad$.

\iind But also $c \sim_a d$,

\iind so by theorem~4.3(v) $\B(a,c,d)$,

\iind so by theorem~2.93(i) $(\tricell ace) \cup (\tricell cde) \equiv
(\tricell ace, \tricell cde) = (\tricell ade)$ and $\disj(\tricell ace, \tricell
cde)$.

\iind By theorem~2.107 $U$ and $V$ are bounded,

\iind so by theorem~4.118(iv) choose contralinear points $a_0,b_0,c_0 \from P$
and contralinear points $a_1,b_1,c_1 \from P$ and a bounded polygon $W$ in $P$,
such that $\triangle{a_0}{b_0}{c_0} \cong \triangle{a_1}{b_1}{c_1}$ and
$T_{a_0b_0c_0}^{a_1b_1c_1}((\tricell cde),W)$ and $\disj(W,U)$.

\iind Then by theorem~4.136(ix) $(\tricell cde) \samearea W$,

\iind so by theorem~4.137(iv) $(\tricell cde) \samecontent W$,

\iind so by theorem~4.137(xiv) $U \cup W \samecontent
(\tricell ace) \cup (\tricell cde) = (\tricell ade) \samecontent V$,

\iind i.e., by theorem~4.137(i,ix), $U \cup W \samecontent V$.

\iind By theorem~2.92(ii) $U \cup W$ is bounded.

\iind Since $(\tricell cde)$ is inhabited, by theorem~4.117(xviii) so is $W$,

\iind so by theorem~2.88(vii) $U \subset U \cup W$,

\iind so by theorem~4.136(xiv) $U \lessarea U \cup W$,

\iind so by theorem~4.137(ii) $U \lesscontent U \cup W$.

\iind Thus we have $U \lesscontent U \cup W \samecontent V$,

\iind so by theorem~4.137(v,x) $U \lesscontent V$.

\ind This shows that, for any discrete pointed polygons $U,V$ in $P$,
$\mu(U) < \mu(V) \imp U \lesscontent V$. \qed }

\theorem 5.78. For any pointed cell $C$ in a plane $P$, with vertices
$b_0,\ldots b_{n-1}$, and any line $l \liesin P$, such that $\forall i:\Z_n\
(b_i \in l \OR b_i \out l)$, the discrete pointed polygon $U$ obtained by
dividing $C$ by $l$, given by theorem~2.111, satisfies
$$ \mu(C) = \mu(U). $$

\indentedlayout{

\proof

Consider any such pointed cell $C$ and line $l$ in a plane $P$.

\ind We retrace the steps in the proof of theorem~2.111.

\ind By theorem~1.4(ii) and theorem~2.17(i) choose points $a_1,a_2 \from P$
such that $a_1 \simapart_{lP} a_2$.

\ind Define the halfplanes $X \equiv (l,a_1)$ and $\compl X \equiv (l,a_2)$.

\ind By theorem~2.105 there are the following cases, (a)--(e).

\ind Suppose case~(a): $\forall i:\Z_n\ (b_i \in l \OR b_i \in \int_P X)$.

\iind Then in theorem~2.111 we choose the polygon $U \equiv (C)$,

\iind which immediately gives $\mu(C) = \mu(U)$.

\ind This shows that $\forall i:\Z_n\ (b_i \in l \OR b_i \in \int_P X) \imp
\mu(C) = \mu(U)$.

\ind Similarly in case~(b): $\forall i:\Z_n\ (b_i \in l \OR b_i \in \int_P
\compl X) \imp \mu(C) = \mu(U)$.

\ind Suppose case~(c): $\exists i,j:\Z_n\ (i \ne j-1,j,j+1 \and b_i,b_j \in l)$.

\iind Choose such $i,j$.

\iind In theorem~2.111 we choose $U \equiv (C_1,C_2)$, where $b_i,b_{i+1},\ldots
b_j$ define a pointed cell $C_1$ and $b_j,b_{j+1},\ldots b_i$ define a pointed
cell $C_2$.

\iind By theorem~5.73 $\mu(C) = \mu(C_1) + \mu(C_2) \equiv \mu(U)$.

\ind This shows that $\exists i,j:\Z_n\ (i \ne j-1,j,j+1 \and b_i,b_j \in l)
\imp \mu(C) = \mu(U)$.

\ind Suppose case~(d): $\exists i,j:\Z_n\ (i \ne j,j+1 \and b_i \in l \and b_j
\simapart_{lP} b_{j+1})$.

\iind Choose such $i,j$.

\iind We choose a point $c\from l$ such that $\B(b_j,c,b_{j+1})$,

\iind and we choose $U \equiv (C_1,C_2)$, where $c,b_i,b_{i+1},\ldots b_j$
define a pointed cell $C_1$ and $c,b_{j+1},\ldots b_i$ define a pointed cell
$C_2$.

\iind By theorem~5.74 $\mu(C) = \mu(C_1) + \mu(C_2) \equiv \mu(U)$.

\ind This shows that $\exists i,j:\Z_n\ (i \ne j,j+1 \and b_i \in l \and b_j
\simapart_{lP} b_{j+1} \imp \mu(C) = \mu(U))$.

\ind Suppose case~(e): $\exists i,j:\Z_n\ (i \ne j \and b_i \simapart_{lP}
b_{i+1} \and b_j \simapart_{lP} b_{j+1})$.

\iind Choose such $i,j$.

\iind We choose points $c,d \from l$ such that $\B(b_i,c,b_{i+1})$ and
$\B(b_j,d,b_{j+1})$,

\iind and we choose $U \equiv (C_1,C_2)$, where $c,b_{i+1},b_{i+2},\ldots
b_j,d$ define a pointed cell $C_1$ and $d,b_{j+1},b_{j+2},\ldots b_i,c$ define a
pointed cell $C_2$.

\iind By theorem~5.75 $\mu(C) = \mu(C_1) + \mu(C_2) \equiv \mu(U)$.

\ind This shows that $\exists i,j:\Z_n\ (i \ne j \and b_i \simapart_{lP} b_{i+1}
\and b_j \simapart_{lP} b_{j+1} \imp \mu(C) = \mu(U))$.

\ind Thus in all cases $\mu(C) = \mu(U)$.

This proves the theorem. \qed }

\theorem 5.79. For any discrete pointed polygon $U$ in a plane $P$, and any
lines $l_1,\ldots l_k \liesin P$, such that $\conlines(U) \cup (l_1,\ldots l_k)$
is definite, the discrete pointed polygon $V$ obtained by dividing $U$ by
$l_1,\ldots l_k$, given by theorem~2.112, satisfies
$$ \mu(U) = \mu(V). $$

\medskip\f
(\i{Definiteness} was defined before theorem~2.107.)

\indentedlayout{

\proof

Consider any plane $P$.

\ind We retrace the steps of the proof of theorem~2.112.

\ind Define an inductive hypothesis $P_k$, for any $k:\Z^+$, as the statement
of the theorem, for $k$ lines $l_1,\ldots l_k$.

\ind We first prove $P_1$.

\ind Consider any discrete pointed polygon $U \equiv (C_1,\ldots C_m)$ in a
plane $P$, and any line $l_1 \liesin P$, such that $\conlines(U) \cup (l_1)$ is
definite.

\iind Apply theorem~2.111 to each of $C_1,\ldots C_m$ in turn, dividing each
one by $l_1$ to obtain pointed polygons $V_1,\ldots V_m$, respectively.

\iind Define the pointed polygon $V \equiv V_1 \cup \cdots \cup V_m$.

\iind By theorem~2.111 $V_1,\ldots V_m$ are discrete.

\iind For any unequal $i,j:\set{1,\ldots m}$, $\disj(C_i,C_j)$
and $(C_i) = V_i$ and $(C_j) = V_j$, so $\disj(V_i,V_j)$.

\iind Hence by theorem~2.88(v) $V$ is discrete.

\iind Then
$$\eqqalign\quad{
\mu(U) &\equiv \sum_{i=1}^m \mu(C_i) &\cr
&= \sum_{i=1}^m \mu(V_i) &\text{by theorem~5.78} \cr
&= \mu(V) &\text{since $V$ is discrete.} \cr
}$$

\ind This proves $P_1$.

\ind Consider any $k:\Z^+$ such that $P_k$ holds.

\iind Consider any discrete pointed polygon $U$ in $P$, and any lines
$l_1,\ldots l_{k+1} \liesin P$, such that $\conlines(U) \cup (l_1,\ldots
l_{k+1})$ is definite.

\iiind As in the proof of theorem~2.112 we divide $U$ by $l_1,\ldots l_k$ to
obtain a discrete pointed polygon $V$.

\iiind By $P_k$, $\mu(U) = \mu(V)$.

\iiind As in theorem~2.112 we then divide $V$ by $l_{k+1}$ to obtain a discrete
pointed polygon $V'$.

\iiind By $P_1$, $\mu(V) = \mu(V')$.

\iiind Thus $\mu(U) = \mu(V')$.

\iind This proves $P_{k+1}$.

\ind This shows that $\forall k:\Z^+\ (P_k \imp P_{k+1})$.

\ind Hence by induction $\forall k:\Z^+\ P_k$.

This proves the theorem. \qed }

\defn A polygon $U$ in a plane $P$ is \i{regular} iff, for every construction
line $l$ of $U$, $U \finer H_P(l)$.

\theorem 5.80. For any pointed cell $C$ and any regular discrete pointed
polygon $V$ in a plane $P$, such that $(C) = V$ and $\conlines(C) \cup
\conlines(V)$ is definite,
$$ \mu(C) = \mu(V). $$

\indentedlayout{

\proof

Consider any plane $P$.

\ind Define an inductive hypothesis $P_m$, for any $m:\Z^+$, as the statement
of the theorem for all $V$ in $P$ with no more than $m$ cells.

\ind Consider any $C,V$ satisfying the conditions of the theorem, where $V
\equiv (D_1)$.

\iind By theorem~2.85(xiii) $C = D_1$,

\iind so by theorem~5.72 $\mu(C) = \mu(D_1) \equiv \mu(V)$.

\ind This proves $P_1$.

\ind Consider any $m:\Z^+$ such that $P_m$ holds.

\iind Consider any $C,V$ satisfying the conditions of the theorem, where $C$
has vertices $b_0,\ldots b_{n-1}$ and $V \equiv (D_1,\ldots D_{m+1})$.

\iiind Since $V$ is pointed choose a point $c \from \int_P D_1$ and a point
$d \from \int_P D_2$.

\iiind Since $\disj(D_1,D_2)$ theorem~2.75(vi) gives $d \in \ext_P D_1$,

\iiind so choose one of the halfplanes $X \equiv (l,a)$ of $D_1$ such that $d
\in \ext_P X$,

\iiind i.e., $d \in \int_P \compl X$.

\iiind Since $c \in \int_P D_1$ we have $c \in \int_P X$.

\iiind Consider any $i:\Z_n$.

\iiiind Now $b_i \in b_{i-1}b_i, b_ib_{i+1}$, where $b_{i-1}b_i$
and $b_ib_{i+1}$ are construction lines of $C$.

\iiiind Since $\conlines(C) \cup \conlines(V)$ is definite, we have $\exists a\
a \in b_{i-1}b_i, b_ib_{i+1}, l \OR \forall a\ a \out b_{i-1}b_i; b_ib_{i+1};
l$.

\iiiind If $\exists a\ a \in
b_{i-1}b_i, b_ib_{i+1}, l$ then $b_i \in l$.

\iiiind If $\forall a\ a \out b_{i-1}b_i; b_ib_{i+1}; l$ then $b_i \out l$.

\iiiind So $b_i \in l \OR b_i \out l$.

\iiind This shows that $\forall i:\Z_n\ (b_i \in l \OR b_i \out l)$,

\iiind so by theorem~2.105 there are five cases, (a)--(e).

\iiind Suppose case~(a): $\forall i:\Z_n\ (b_i \in l \OR b_i \in \int_P X)$.

\iiiind Now $(D_2) \subseteq V = (C)$,

\iiiind so by theorem~2.85(xiii) and theorem~2.104 $D_2 \subseteq C
\subseteq (X)$,

\iiiind so $d \in \int_P\, (X)$, so $d \in \int_P X$,

\iiiind contrary to $d \in \int_P \compl X$ above.

\iiind This rules out case~(a).

\iiind Suppose case~(b): $\forall i:\Z_n\ (b_i \in l \OR b_i \in \int_P \compl
X)$.

\iiiind Now $(D_1) \subseteq V = (C)$,

\iiiind so by theorem~2.85(xiii) and theorem~2.104 $D_1 \subseteq C
\subseteq (\compl X)$,

\iiiind so $c \in \int_P\, (\compl X)$, so $c \in \int_P \compl X$,

\iiiind contrary to $c \in \int_P X$ above.

\iiind This rules out case~(b).

\iiind Hence one of the other three cases must hold:

\iiiind case~(c): $\exists i,j:\Z_n\ (i \ne j-1,j,j+1 \and b_i,b_j \in l)$

\iiiind case~(d): $\exists i,j:\Z_n\ (i \ne j,j+1 \and b_i \in l \and b_j
\simapart_{lP} b_{j+1})$

\iiiind case~(e): $\exists i,j:\Z_n\ (i \ne j \and b_i \simapart_{lP} b_{i+1}
\and b_j \simapart_{lP} b_{j+1})$.

\iiind In each of these cases choose such $i,j$.

\iiind In case~(d) choose a point $c \from l$ such that $\B(b_j,c,b_{j+1})$.

\iiind In case~(e) choose points $c,d \from l$ such that $\B(b_i,c,b_{i+1})$
and $\B(b_j,d,b_{j+1})$.

\iiind Then by theorem~2.101, theorem~2.102 or theorem~2.103 choose disjoint
pointed cells $C_1,C_2$ in $P$ such that $(C)=(C_1,C_2)$ and $C_1 = C \cap (X)$
and $C_2 = C \cap (\compl X)$ and $\conlines(C_1) \cup \conlines(C_2) =
\conlines(C) \cup (l)$.

\iiind Since $V$ is regular we have $V \finer H_P(l) \equiv ((X),(\compl X))$,

\iiind so choose $V_1$ as the sequence of cells $D_j$ in $V$ such that $D_j
\subseteq (X)$ and $V_2$ as the sequence of cells $D_j$ in $V$ such that
$D_j \subseteq (\compl X)$.

\iiind Suppose there are no cells in $V_1$.

\iiiind Then $\forall j:\set{1,\ldots m+1}\ D_j \subseteq (\compl X)$,

\iiiind so $V \subseteq ((\compl X))$,

\iiiind so $(C_1) \subseteq (C_1,C_2) = (C) = V \subseteq ((\compl X))$,

\iiiind so $C_1 \subseteq (\compl X)$.

\iiiind Since $C_1$ is pointed choose a point $e \from \int_P C_1$.

\iiiind Then $e \in \int_P (\compl X)$, i.e., $e \in \int_P \compl X$.

\iiiind But this is impossible since $C_1 = C \cap (X)$.

\iiind This shows that $V_1$ has at least one cell and so is a polygon.

\iiind Similarly $V_2$ has at least one cell and so is a polygon.

\iiind $V_1$ and $V_2$ are regular discrete pointed polygons, since $V$
is.

\iiind Also $V_1 \subseteq ((X))$ and $V_2 \subseteq ((\compl X))$,

\iiind so $V_1 \cap ((X)) = V_1$ and $V_2 \cap ((X))$ is uninhabited,

\iiind so
$$\eqqalign\quad{
(C_1)
&= (C \cap (X))
\equiv (C) \cap ((X))
= V \cap ((X)) &\cr
&= V_1 \cap ((X)) \ \cup\ V_2 \cap ((X)) &\text{since $V = V_1 \cup V_2$} \cr
&= V_1 &\text{by theorem~2.86(iv)} \cr
}$$

\iiind and similarly $(C_2) = V_2$.

\iiind Note that $\conlines(C_1) \cup \conlines(V_1) \subseteq \conlines(C) \cup
\conlines(V)$, and so is definite,

\iiind and similarly $\conlines(C_2) \cup \conlines(V_2)$ is definite.

\iiind Since $V_1$ and $V_2$ each have fewer cells than $V$ we can apply $P_m$
to give $\mu(C_1) = \mu(V_1)$ and $\mu(C_2) = \mu(V_2)$.

\iiind Thus
$$\hskip-10pt\eqqalign\ {
\mu(C) &= \mu(C_1) + \mu(C_2)
&\text{by theorem~5.73, theorem~5.74, theorem~5.75}\cr
&= \mu(V_1) + \mu(V_2) &\cr
&= \mu(V) &\text{by definition of $\mu$ on discrete pointed polygons.}\cr
}$$

\iind This shows that the theorem holds when $V$ has $m+1$ cells.

\iind Since we are already assuming $P_m$ this gives $P_{m+1}$.

\ind This shows that $\forall m:\Z^+\ (P_m \imp P_{m+1})$.

\ind Hence by induction $\forall m:\Z^+\ P_m$.

This proves the theorem. \qed }

\theorem 5.81. For any discrete pointed polygons $U,V$ in a plane $P$ such
that $\conlines(U) \cup \conlines(V)$ is definite,

\item{(i)} $U \subseteq V \imp \mu(U) \le \mu(V)$

\item{(ii)} $U \subset V \imp \mu(U) < \mu(V)$

\item{(iii)} $U = V \imp \mu(U) = \mu(V)$.

\indentedlayout{

\proof

Consider any plane $P$.

\ind First we prove a special case of part~(iii).

\ind Consider any discrete pointed polygons $U \equiv (C_1,\ldots C_m)$ and $V
\equiv (D_1,\ldots D_n)$ such that $\conlines(U) \cup \conlines(V)$ is definite,
and moreover $U$ is regular, $U \finer V$ and $U = V$.

\iind For each $j:\set{1,\ldots n}$, define $I_j \equiv \comp{i:\set{1,\ldots
m}}{C_i \subseteq D_j}$.

\iind Since $U \finer V$ we have $I_1 \cup \cdots \cup I_n = \set{1,\ldots m}$;

\iind and, since $C_1,\ldots C_m$ are inhabited and $V$ is discrete, the sets
$I_1,\ldots I_n$ actually form a partition of $\set{1,\ldots m}$.

\iind For each $j:\set{1,\ldots n}$, define $U_j \equiv \bigcup_{i:I_j} (C_i)$,
i.e., $U_j$ is the sequence of cells $C_i$ of $U$ for which $C_i \subseteq D_j$.

\iind Since $U \finer V$ the condition $\bigwedge_{i=1}^m \bigl(
\bigvee_{j=1}^n C_i \subseteq D_j \OR \bigwedge_{j=1}^n \disj(C_i,D_j) \bigr)$
holds,

\iind so by theorem~2.113(ii) $\bigwedge_{j=1}^n \bigvee_{i=1}^m C_i
\subseteq D_j$,

\iind i.e., for each $j:\set{1,\ldots n}$, $I_j$ is non-empty and $U_j$
contains at least one cell and so is a polygon.

\iind Consider any $j:\set{1,\ldots n}$.

\iiind For each $i:\set{1,\ldots m}$, $C_i \cap D_j = C_i$ if $i \in I_j$, and
$C_i \cap D_j$ is uninhabited if not.

\iiind So
$$\eqalign{
U_j &\equiv \bigcup_{i:I_j} (C_i)
= \bigcup_{i:I_j} (C_i \cap D_j) \ \cup\
\bigcup_{i:\set{1,\ldots m}\setminus I_j} (C_i \cap D_j)
\cr&
= \bigcup_{i=1}^m (C_i \cap D_j)
\equiv U \cap (D_j)
= V \cap (D_j)
= (D_j).
}$$

\iiind $U_j$ is regular, discrete and pointed, since $U$ is.

\iiind Note that $\conlines(U_j) \cup \conlines(D_j) \subseteq \conlines(U) \cup
\conlines(V)$, and so is definite.

\iiind Hence by theorem~5.80 $\mu(D_j) = \mu(U_j)$.

\iind This shows that $\bigwedge_{j=1}^n \mu(D_j) = \mu(U_j)$.

\iind This gives
$$ \mu(U) \equiv \sum_{i=1}^m \mu(C_i)
= \sum_{j=1}^n \sum_{i:I_j} \mu(C_i)
\equiv \sum_{j=1}^n \mu(U_j)
= \sum_{j=1}^n \mu(D_j)
\equiv \mu(V). $$

\ind This proves part~(iii) in the case where $U$ is regular and $U \finer
V$.~(*)

\medbreak

\ind (i,ii)

\ind Consider any discrete pointed polygons $U \equiv (C_1,\ldots C_m)$ and $V$
such that $\conlines(U) \cup \conlines(V)$ is definite.

\iind Suppose $U \subseteq V$.

\iiind $U$ and $V$ have construction lines $l_1,\ldots l_k$.

\iiind Apply theorem~2.112 to divide $V$ by $l_1,\ldots l_k$, obtaining a
discrete pointed polygon $V' \equiv (D_1,\ldots D_n)$ such that $V = V'$ and $V'
\finer V$ and $V' \finer H_P(l_1),\ldots H_P(l_k)$ and $\conlines(V') \subseteq
(l_1,\ldots l_k)$.

\iiind Thus $V'$ is regular.

\iiind Every construction line $l$ of $U$ is in $(l_1,\ldots l_k)$, so $V'
\finer H_P(l)$.

\iiind Applying theorem~2.113(i,a) to $V'$ and $U$ gives
$\bigwedge_{j=1}^n \bigl( \bigvee_{i=1}^m D_j \subseteq C_i \OR
\bigwedge_{i=1}^m \disj(D_j,C_i) \bigr)$.

\iiind For every $i:\set{1,\ldots m}$, define $J_i \equiv \comp{j:\set{1,\ldots
n}}{D_j \subseteq C_i}$, and also define $J' \equiv \comp{j:\set{1,\ldots
n}}{\bigwedge_{i=1}^m \disj(D_j,C_i)}$;

\iiind then $J_1 \cup \cdots \cup J_m \cup J' = \set{1,\ldots n}$;

\iiind and, since every $D_j$ is inhabited and $U$ is discrete, the sets
$J_1,\ldots J_m,J'$ partition $\set{1,\ldots n}$.

\iiind Note that $U \subseteq V = V'$,

\iiind so by theorem~2.113(ii) (applied to $V'$ and $U$), $\bigwedge_{i=1}^m
\bigvee_{j=1}^n D_j \subseteq C_i$,

\iiind i.e., for each $i:\set{1,\ldots m}$, $J_i$ is nonempty.

\iiind Now, for all $i,k:\set{1,\ldots m}$ and $j:J_k$, $C_i \cap D_j =
D_j$ if $i=k$, and $C_i \cap D_j$ is uninhabited if $i \ne k$;

\iiind also $\bigwedge_{i=1}^m \bigwedge_{j:J'} \uninhab(C_i \cap D_j)$.

\iiind Define $U' \equiv \bigcup_{i=1}^m \bigcup_{j:J_i} (D_j)$, which consists
of some of the cells of $V'$;

\iiind hence $U'$ is a regular discrete pointed polygon and $U' \finer U$.

\iiind Also
$$\eqqalign{\kern-180pt}{
U
&= U \cap V' &\text{since $U \subseteq V = V'$}\cr
&\equiv \bigcup_{i=1}^m \bigcup_{j=1}^n (C_i \cap D_j)
= \bigcup_{i,k=1}^m \bigcup_{j:J_k} (C_i \cap D_j) \ \cup \
\bigcup_{i=1}^m \bigcup_{j:J'} (C_i \cap D_j) &\cr
&= \bigcup_{i=1}^m \bigcup_{j:J_i} (D_j)
\equiv U'; &\cr
}$$

\iiind so
$$\eqqalign\quad{
\mu(V)
&= \mu(V') &\text{by $(*)$ above} \cr
&\equiv \sum_{j=1}^n \mu(D_j) &\cr
&= \sum_{i=1}^m \sum_{j:J_i} \mu(D_j) + \sum_{j:J'} \mu(D_j) &\cr
&\ge \sum_{i=1}^m \sum_{j:J_i} \mu(D_j) &\cr
&\equiv \mu(U') &\cr
&= \mu(U) &\text{by $(*)$ above,} \cr
}$$
as required for part~(i).

\iiind For part~(ii), suppose also $U \subsetll V$.

\iiiind Then $U' = U \subsetll V = V'$,

\iiiind so choose a point $a$ such that $a \in \ext_P U'$ and $a \in \int_P V'$.

\iiiind Choose $j:\set{1,\ldots n}$ such that $a \in \int_P D_j$.

\iiiind Consider any $i:\set{1,\ldots m}$ such that $j:J_i$.

\iiiiind Then $D_j$ is one of the cells of $U'$,

\iiiiind so $a \in \int_P U'$,

\iiiiind which gives a contradiction with $a \in \ext_P U'$.

\iiiind This shows that $\NOT \bigvee_{i=1}^m \, j:J_i$,

\iiiind so $j \in J'$,

\iiiind so
$$ \mu(V) = \mu(V') = \mu(U') + \sum_{j:J'} \mu(D_j)
\ge \mu(U') + \mu(D_j)
> \mu(U')
= \mu(U). $$

\iiind This shows that $U \subsetll V \imp \mu(U) < \mu(V)$.

\iind This shows that $U \subseteq V \imp \mu(U) \le \mu(V)$ and
$U \subset V \imp \mu(U) < \mu(V)$.

\ind This proves parts~(i,ii).

\medbreak

\ind (iii) follows immediately from part~(i).

This proves the theorem. \qed }

\bigbreak\f
The limitations of this theory of area measurement should be noted. We have not
proved $U \samearea V \imp \mu(U) = \mu(V)$ or $U \lessarea V \imp \mu(U) <
\mu(V)$. Consequently we cannot exclude the possibility that $U \lessarea U$ or
$U \lesscontent U$.

We could try to overcome this by modifying the definition of $\samearea$: for
any discrete pointed polygons $U,V$, define $U \samearea^* V$ iff there exist
discrete pointed polygons $W_1,W_2$ such that $\conlines(U) \cup \conlines(W_1)$
and $\conlines(V) \cup \conlines(W_2)$ are definite and $U = W_1$ and $W_1 \cong
W_2$ and $W_2 = V$. Then it follows by theorem~5.81 and theorem~5.76(i) that if
$U \samearea^* V$ then $\mu(U) = \mu(W_1) = \mu(W_2) = \mu(V)$. Modified
relations
$\lessarea^*,\lesseqarea^*,\samecontent^*,\lesscontent^*,\lesseqcontent^*$ could
be defined similarly. This is sufficient to rule out $U \lessarea^* U$. However,
this is not an attractive option as it then becomes impossible to prove the
analogue of theorem~4.136(xvii), $U \samearea^* U' \and V \samearea^* V' \and
\disj(U,V) \and \disj(U',V') \imp U \cup V \samearea^* U' \cup V'$. This would
block the proof of $\mu(U) = \mu(V) \imp U \samecontent^* V$ (see theorem~5.77).

\subhead{5.11. Triple models}
In this section we consider $\IOCG(\Cal R)\equiv\iocgeom{_0}$, the triple model
of incidence-order-congruence geometry, defined in \S0.22, based on any
Pythagorean substantial ordered field $\Cal R \equiv\orf{}$. By
theorem~3.71 $\IOCG(\Cal R)$ is Euclidean. (We drop the $0$ subscripts on the
relation symbols $\out, \in, \B$, etc.)

We aim to establish the relations between the ordered field $\Cal R$ used to
generate the geometry, the ordered field $\DVR$ of directed vector ratios
derived from the geometry, and the ordered abelian group $\Cal P_{0,1}(l)$ of
points on a line $l$, defined in \S4.13.

Recall that in \S3.9 we defined a function $F$ from vectors to triples by
$$ \forall a,b\ F(\vec ab) \equiv b-a, $$
and from there defined a function $F^*$ from vector ratios to $\Cal R$, and an
isomorphism $F^\dagger$ from directed vector ratios to $\Cal R$.

\theorem 5.82. $\forall^\# a,b\ \forall^\# c,d\
F^\dagger\bigl( M^{\seg cd}_{\seg ab} \bigr) = \frac{\norm{d-c}}{\norm{b-a}}$

\indentedlayout{

\proof

Consider any separate points $a,b$ and any separate points $c,d$.

\ind Then $M^{\seg cd}_{\seg ab} \equiv +(\v,\u)$, where $\u,\v$ are vectors
such that $\mod\u \cong \seg ab$ and $\mod\v \cong \seg cd$ and $\v \isosense
\u$.

\ind Then by theorem~3.77(i) $F^\dagger\bigl(M^{\seg cd}_{\seg ab}\bigr) \equiv
F^\dagger(+(\v,\u)) = F^*(\v,\u) = t: \R^+$, where $F(\v) = tF(\u)$.

\ind Writing $\u \equiv \vec{a'}{b'}$ and $\v \equiv \vec{c'}{d'}$, we have
$d'-c' = t(b'-a')$, so $\norm{d'-c'} = t\norm{b'-a}$,

\ind so $F^\dagger\bigl(M^{\seg cd}_{\seg ab}\bigr) = t
= \frac{\norm{d'-c'}}{\norm{b'-a'}} = \frac{\norm{d-c}}{\norm{b-a}}$.

This shows that $\forall^\# a,b\ \forall^\# c,d\ F^\dagger\bigl(M^{\seg
cd}_{\seg ab}\bigr) = \frac{\norm{d-c}}{\norm{b-a}}$. \qed }

\theorem 5.83. For any line $l: L_0$ and any separate points $a,b\in l$, there
is an isomorphism of ordered abelian groups $i:\Cal R\to\Cal P_{a,b}(l)$,
defined by $\forall x:\R\ i(x) \equiv a + x(b-a)$.

\indentedlayout{

\proof

Consider any line $l: L_0$ and separate points $a,b\from l$.

\ind Define $i:\R\to points(l)$ as stated above.

\ind Note that, for any $x:\R$, $i(x)-a = x(b-a) \propto b-a$, so $i(x) \in ab
= l$.

\ind Also $i(0) = a$.

\ind For any $x,y:\R$,
$$\eqqalign\quad{
i(x) < i(y)
&\iff \T(a,b,i(x),i(y)) &\cr
&\iff a-b \isosense i(x)-i(y) &\text{by theorem~2.118(ii)} \cr
&\iff a-b \isosense (y-x)(a-b) & \cr
&\iff y-x > 0 &\text{by theorem~0.47(iii)} \cr
&\iff x < y. &\cr
}$$

\ind This shows that $\forall x,y:\R\ (i(x) < i(y) \iff x < y)$.

\ind Consider any $x,x',y,y':\R$ such that $x < x'$ and $y < y'$ and $x'-x =
y'-y$.

\iind Then $\norm{i(x')-i(x)}^2 = (x'-x)^2 \norm{b-a}^2
= (y'-y)^2 \norm{b-a}^2 = \norm{i(y')-i(y)}^2$,

\iind so $\seg{i(x)}{i(x')} \cong \seg{i(y)}{i(y')}$.

\iind We also have $i(x) < i(x')$ and $i(y) < i(y')$.

\iind So by theorem~4.111(i) $i(x')-i(x) = i(y')-i(y)$ (using the algebraic
structure on $\Cal P_{a,b}(l)$, not subtraction of triples).

\ind This shows that $\forall x,x',y,y':\R\ (x < x' \and y < y' \and x'-x =
y'-y \imp i(x')-i(x) = i(y')-i(y))$.

\ind Then, by theorem~0.14, $i:\Cal R \to \Cal P_{a,b}(l)$ is a homomorphism of
ordered abelian groups.

\ind Consider any point $c\from l$.

\iind Choose $x \equiv \frac{(b-a)\cdot(c-a)}{\norm{b-a}^2} : \R$.

\iind Since $c-a \propto b-a$ theorem~0.50 gives $i(x)
= a + \frac{((b-a)\cdot(c-a))(b-a)}{\norm{b-a}^2} = a +
\frac{((b-a)\cdot(b-a))(c-a)}{\norm{b-a}^2} = a + (c-a) = c$.

\iind Thus $\exists x:\R\ i(x) = c$.

\ind This shows that $\forall c\from l\ \exists x:\R\ i(x) = c$, i.e., $i$ is
surjective.

\ind We have already shown that $i$ is order-preserving, and hence is two-to-two
(positively injective).

\ind Thus $i:\Cal R \to \Cal P_{a,b}(l)$ is an isomorphism of ordered abelian
groups.

This proves the theorem. \qed }

\theorem 5.84. For any line $l: L_0$ and any separate points $a,b\in l$,
$F^\dagger \circ f \circ i$ equals the identity function on $\R$, where
$F^\dagger:\DVR\to\Cal R$ is the isomorphism of ordered division algebras
defined in \S3.9, $f:\Cal P_{a,b}(l) \to \DVR$ is the coordinate function on $l$
defined in \S3.7 (and shown to be an isomorphism of ordered abelian groups in
theorem~5.45(ii)), and $i:\Cal R \to \Cal P_{a,b}(l)$ is the isomorphism of
ordered abelian groups defined in theorem~5.83.

\indentedlayout{

\proof

Consider any line $l: L_0$ and any separate points $a,b\in l$.

\ind Consider any $x: \R$.

\iind Then $i(x) \equiv a + x(b-a) \in l$.

\iind By theorem~3.31(x) choose a point $c\from l$ such that $\vec ac,
\vec{i(x)}c \isosense \u$, where $\u \equiv \vec ab$.

\iind Then $f(i(x)) \equiv ((\vec ac,\u),(\vec{i(x)}c, \u)): DVR$,

\iind so $F^\dagger(f(i(x)))
\equiv F^*(\vec ac,\u) - F^*(\vec{i(x)}c, \u)
= t - s$, where $F(\vec ac) = tF(\u)$ and $F(\vec{i(x)}c) = sF(\u)$.

\iind Thus $c-a = t(b-a)$ and $c - i(x) = c - a - x(b-a) = s(b-a)$,

\iind so $x(b-a) = t(b-a) - s(b-a)$,

\iind so $F^\dagger(f(i(x))) = t-s = x$.

\ind This shows that $F^\dagger \circ f \circ i$ equals the identity function on
$\R$.

This proves the theorem. \qed }

\newpage

\ifx\globalsisloaded\relax\else
\let\globalsisloaded=\relax\fi

\def\runninghead{\S6: The Archimedean axiom}

\head{Chapter 6: The Archimedean Axiom}

\bigbreak\f
\S6.1. Archimedean axiom for Euclidean incidence-order geometries

\f
\S6.2. Archimedean axiom for incidence-order-congruence geometries

\f
\S6.3. Archimedean length measurement

\f
\S6.4. Relation between the length-measurement function and the oag $\Cal
P_{0,1}(l)$

\f
\S6.5. Relation between Euclidean and Archimedean length-measurement

\bigskip\f
We shall give two versions of the Archimedean axiom, one for Euclidean
incidence-order geometries and the other for incidence-order-congruence
geometries. They are equivalent for Euclidean incidence-order-congruence
geometries.

In this chapter the variables $k,m,n$ (possibly with subscripts) range over
positive integers. The variables $\u,\v$ range over vectors. The variables
$A,B,C$ range over positive line segments.

\subhead{6.1. Archimedean axiom for Euclidean incidence-order geometries}
In this section consider an arbitrary Euclidean incidence-order geometry.
All the theorems of chapters~1, 2 and 3 apply.

\defn A Euclidean incidence-order geometry is \i{Archimedean} iff
it satisfies the axiom

6.1 $\forall\u,\v\ (\u \isosense \v \imp \exists n\ n\u-\v \isosense \u)$.

\theorem 6.1. For any substantial ordered division algebra $\Cal R$,
the triple model $\IOCG(\Cal R)$ is Archimedean iff $\Cal R$ is.

\indentedlayout{

\proof

Consider any substantial ordered division algebra $\Cal R \equiv \orf{}$.

\ind By theorem~2.117 the triple model $\IOCG(\Cal R)$ is an incidence-order
geometry,

\ind and by theorem~3.71 it is Euclidean, so vectors can be defined on it.

\ind Recall the function $F$ from vectors to triples in \S3.9, defined by
$\forall a,b\ F(\vec ab) \equiv b-a$.

\ind Suppose $\Cal R$ is Archimedean.

\iind Consider any vectors $\u,\v$ such that $\u \isosense \v$.

\iiind By theorem~3.74(viii) $F(\u) \isosense F(\v)$, using the relation
$\isosense$ on tuples defined in \S0.21,

\iiind so choose $t:\R^+$ such that $tF(\u) = F(\v)$.

\iiind Since $\Cal R$ is Archimedean choose a rational number $q$ such that $t
< \rat q$. (Recall that $\rat q$ is the element of $\R$ corresponding to $q$.)

\iiind Choose a positive integer $n$ such that $q < n$.

\iiind Then $t < \rat q < \rat n$,

\iiind so by theorem~3.74(iii,iv,v) $F(n\u-\v) = \rat n F(\u) - F(\v) = (\rat n
- t)F(\u) \isosense F(\u)$,

\iiind so by theorem~3.74(viii) $n\u-\v \isosense \u$.

\iiind Thus $\exists n\ n\u-\v \isosense \u$.

\iind This shows that $\forall\u,\v\ (\u\isosense\v \imp
\exists n\ n\u-\v \isosense \u)$,

\iind i.e., $\IOCG(\Cal R)$ is Archimedean.

\ind This shows that if $\Cal R$ is Archimedean, so is $\IOCG(\Cal R)$.

\ind Conversely suppose $\IOCG(\Cal R)$ is Archimedean.

\iind Consider any $x:\R$.

\iiind Then $0 < x \OR x < 1$.

\iiind Suppose $0 < x$.

\iiiind Choose points $a \equiv (0,0,0)$ and $b \equiv (1,0,0)$ and $c \equiv
(x,0,0)$.

\iiiind Then $x(b-a) = c-a$, i.e., $F(\vec ab) \isosense F(\vec ac)$,

\iiiind so by theorem~3.74(viii) $\vec ab \isosense \vec ac$,

\iiiind so by the Archimedean axiom~6.1 choose $n$ such that $n\cdot\vec
ab-\vec ac \isosense \vec ab$.

\iiiind Then by theorem~3.74(iii,iv,v,viii) $(\rat n - x,0,0)
= \rat n (b-a) - (c-a) = F(n\cdot\vec ab-\vec ac) \isosense F(\vec ab) = b-a =
(1,0,0)$,

\iiiind so $\rat n - x > 0$,

\iiiind so $x < \rat n$.

\iiiind Thus $\exists q:\Q\ x < \rat q$.

\iiind This shows that $0 < x \imp \exists q:\Q\ x < \rat q$.

\iiind It is immediate that $x < 1 \imp \exists q:\Q\ x < \rat q$.

\iiind Hence in both cases $\exists q:\Q\ x < \rat q$.

\iind This shows that $\forall x:\R\ \exists q:\Q\ x < \rat q$, i.e.,
$\Cal R$ is Archimedean.

\ind This shows that if $\IOCG(\Cal R)$ is Archimedean, so is $\Cal R$.

This proves the theorem. \qed }

\theorem 6.2. Any Euclidean incidence-order geometry is Archimedean iff its
ordered division algebra $\DVR$ of directed vector ratios is Archimedean.

\indentedlayout{

\proof

Consider any Euclidean incidence-order geometry $\G$ and its algebra $\DVR$ of
directed vector ratios.

\ind Suppose $\G$ is Archimedean.

\iind Consider any $x:DVR$.

\iiind Then $x \equiv (A,B)$, for some vector ratios $A,B$,

\iiind where $A \equiv (\v,\u)$, for some vectors $\u,\v$ such that $\u
\isosense \v$.

\iiind By the Archimedean axiom~6.1 choose $n$ such that $n\u-\v \isosense \u$.

\iiind Then
$$\eqqalign\quad{
x &= (+A)-(+B) &\text{by theorem~3.48(ii)} \cr
&< +A \equiv +(\v,\u) &\text{by theorem~3.46(iv)} \cr
&< \rat n &\text{by theorem~3.52(ii)} \cr
}$$

\iiind Thus $\exists q:\Q\ x < \rat q$.

\iind This shows that $\forall x:DVR\ \exists q:\Q\ x < \rat q$, i.e.,
$\DVR$ is Archimedean.

\ind This shows that if $\G$ is Archimedean, so is $\DVR$.

\ind Conversely suppose $\DVR$ is Archimedean.

\iind Consider any vectors $\u,\v$ such that $\u \isosense \v$.

\iiind Then $+(\v,\u)$ is a directed vector ratio,

\iiind so since $\DVR$ is Archimedean choose a rational number $q$ such that
$+(\v,\u) < \rat q$.

\iiind Choose a positive integer $n$ such that $q < n$.

\iiind Then $+(\v,\u) < \rat q < \rat n$,

\iiind so by theorem~3.52(ii) $n\u-\v \isosense \u$.

\iiind Thus $\exists n\ n\u-\v \isosense \u$.

\iind This shows that $\forall\u,\v\ (\u \isosense \v \imp \exists n\ n\u-\v
\isosense \u)$, i.e., $\G$ is Archimedean.

\ind This shows that if $\DVR$ is Archimedean, so is $\G$.

This proves the theorem. \qed }

\theorem 6.3. (Pascal's theorem) In any Archimedean Euclidean incidence-order
geometry,
$$\eqalign{
\forall^\#l,l'\ \forall o\from l,l'\ \forall a,b,c\from l\
\forall a',b',c'\from l'\ (&a \sim_o b,c \and a' \sim_o b',c' \and
bc' \preparallel b'c \and ac' \preparallel a'c
\cr&
\imp ab' \preparallel a'b)
}$$

\medskip\f
(Recall that we proved this for Euclidean incidence-order-congruence geometries
in theorem~5.39.)

\indentedlayout{

\proof

Consider any Archimedean Euclidean incidence-order geometry.

\ind Construct the ordered division algebra $\DVR$ for the geometry.

\ind By theorem~6.2 $\DVR$ is Archimedean,

\ind so by theorem~0.36 $\DVR$ is an ordered field.

\ind Consider any separate lines $l,l'$, any point $o \from l,l'$, any points
$a,b,c\from l$ such that $a \sim_o b,c$, and any points $a',b',c'\from l'$, such
that $a' \sim_o b',c'$, with $bc' \preparallel b'c$ and $ac' \preparallel a'c$.

\iind Then $\vec oa \isosense \vec ob, \vec oc$ and $\vec o{a'} \isosense \vec
o{b'}, \vec o{c'}$,

\iind and $l \meets_o l'$ and $b',c' \apart o$, so $b',c' \out l = oc = oa$,

\iind so the points $o,c,b'$ are contralinear, as are $o,a,c'$ and $o,a,b'$,

\iind so by theorem~3.37(i) $\propB{\vec oc}{\vec ob}{\vec o{b'}}{\vec o{c'}}$
and $\propB{\vec oa}{\vec oc}{\vec o{c'}}{\vec o{a'}}$,

\iind so $(\vec oc, \vec ob) = (\vec o{b'}, \vec o{c'})$ and
$(\vec oa,\vec oc) = (\vec o{c'}, \vec o{a'})$ (as vector ratios).

\iind Now
$$\eqqalign\quad{
+((\vec o{c'},\vec o{a'}) \times (\vec o{b'},\vec o{c'}))
&= +(\vec o{c'},\vec o{a'}) \times +(\vec o{b'},\vec o{c'})
&\text{by theorem~3.48(iii)} \cr
&= +(\vec o{b'},\vec o{c'}) \times +(\vec o{c'},\vec o{a'})
&\text{since $\DVR$ is a field} \cr
&= +((\vec o{b'},\vec o{c'}) \times (\vec o{c'},\vec o{a'}))
&\text{by theorem~3.48(iii),} \cr
}$$

\iind so by theorem~3.46(i)
$(\vec o{c'},\vec o{a'}) \times (\vec o{b'},\vec o{c'}) = (\vec o{b'},\vec
o{c'}) \times (\vec o{c'},\vec o{a'})$.

\iind Hence
$$\eqqalign\quad{
(\vec oa,\vec ob)
&= (\vec oa, \vec oc) \times (\vec oc,\vec ob) &\text{by theorem~3.40(ii)} \cr
&= (\vec o{c'}, \vec o{a'}) \times (\vec o{b'},\vec o{c'}) &\cr
&= (\vec o{b'},\vec o{c'}) \times (\vec o{c'},\vec o{a'}) &\cr
&= (\vec o{b'},\vec o{a'}) &\text{by theorem~3.40(ii),} \cr
}$$

\iind i.e., $\propB{\vec oa}{\vec ob}{\vec o{b'}}{\vec o{a'}}$,

\iind so by theorem~3.37(i) $ab' \preparallel a'b$.

\ind This shows that $\forall^\#l,l'\ \forall o\from l,l'\ \forall a,b,c\from
l\ \forall a',b',c'\from l'\ (a \sim_o b,c \and a' \sim_o b',c' \and bc'
\preparallel b'c \and ac' \preparallel a'c \imp ab' \preparallel a'b)$.

This proves the theorem. \qed }

\subhead{6.2. Archimedean axiom for incidence-order-congruence geometries}
In this section consider an arbitrary incidence-order-congruence geometry,
$\iocgeom{}$. All the theorems of chapters~1, 2 and 4 apply.

\defn (Lower and upper measures of one positive line segment relative to
another) Define
$$ \forall A,B\ \forall m,n\ \cases{
L^B_A(m,n) \iff m\cdot A \shorter n\cdot B \cr
U^B_A(m,n) \iff m\cdot A \longer n\cdot B.
}$$

\theorem 6.4. For any positive line segments $A,B$,

\item{(i)} $\forall m,n\ (L^B_A(m,n) \iff U^A_B(n,m))$,

\item{(ii)} $\forall k,m,n\ (L^B_A(m,n) \iff L^B_A(km,kn))$,

\item{(iii)} $\forall k,m,n\ (U^B_A(m,n) \iff U^B_A(km,kn))$,

\item{(iv)} $\forall m_1,m_2,n_1,n_2\ (L^B_A(m_2,n_2) \and
\frac{m_1}{n_1} < \frac{m_2}{n_2} \imp L^B_A(m_1,n_1))$,

\item{(v)} $\forall m_1,m_2,n_1,n_2\ (U^B_A(m_1,n_1) \and
\frac{m_1}{n_1} < \frac{m_2}{n_2} \imp U^B_A(m_2,n_2))$,

\item{(vi)} $\NOT\,\exists m,n\ (L^B_A(m,n) \and U^B_A(m,n))$,

\item{(vii)} $\forall m_1,n_1,m_2,n_2\ (\frac{m_1}{n_1} < \frac{m_2}{n_2} \imp
L^B_A(m_1,n_1) \OR U^B_A(m_2,n_2))$.

\indentedlayout{

\proof

Consider any positive line segments $A,B$.

\ind (i) is immediate.

\medbreak

\ind (ii)

\ind Consider any $k,m,n$.

\iind Then
$$\eqqalign\quad{
L^B_A(m,n) &\iff m\cdot A \shorter n\cdot B &\cr
&\iff k\cdot(m\cdot A) \shorter k\cdot(n\cdot B)
&\text{by theorem~4.98(iv)}\cr
&\iff (km)\cdot A \shorter (kn)\cdot B &\text{by theorem~4.98(iii)}\cr
&\iff L^B_A(km,kn). &\cr
}$$

\ind This shows that $\forall k,m,n\ (L^B_A(m,n) \iff L^B_A(km,kn))$.

\medbreak

\ind (iii) follows from parts~(i) and (ii).

\medbreak

\ind (iv)

\ind Consider any $m_1,m_2,n_1,n_2$ such that $L^B_A(m_2,n_2)$ and
$\frac{m_1}{n_1} < \frac{m_2}{n_2}$.

\iind By part~(ii), $L^B_A(n_1m_2,n_1n_2)$,

\iind but also $m_1n_2 < n_1m_2$,

\iind so
$$\eqqalign\quad{
(m_1n_2)\cdot A
&\shorter (n_1m_2)\cdot A &\text{by theorem~4.98(v)}\cr
&\shorter (n_1n_2)\cdot B &\text{since $L^B_A(n_1m_2,n_1n_2)$}\cr
}$$

\iind so $L^B_A(m_1n_2,n_1n_2)$,

\iind so by part~(ii) $L^B_A(m_1,n_1)$.

\ind This shows that $\forall m_1,m_2,n_1,n_2\ (L^B_A(m_2,n_2) \and
\frac{m_1}{n_1} < \frac{m_2}{n_2} \imp L^B_A(m_1,n_1))$.

\medbreak

\ind (v) follows from parts~(i) and (iv).

\medbreak

\ind (vi) is immediate.

\medbreak

\ind (vii)

\ind Consider any $m_1,n_1,m_2,n_2$ such that $\frac{m_1}{n_1} <
\frac{m_2}{n_2}$.

\iind Then $m_1n_2 < n_1m_2$,

\iind so by theorem~4.98(v) $(m_1n_2)\cdot A \shorter (n_1m_2)\cdot A$,

\iind so $(m_1n_2)\cdot A \shorter (n_1n_2)\cdot B \OR
(n_1n_2)\cdot B \shorter (n_1m_2)\cdot A$,

\iind so $L^B_A(m_1n_2,n_1n_2) \OR U^B_A(n_1m_2,n_1n_2)$,

\iind so by parts~(ii) and (iii) $L^B_A(m_1,n_1) \OR U^B_A(m_2,n_2)$.

\ind This shows that $\forall m_1,n_1,m_2,n_2\ (\frac{m_1}{n_1} <
\frac{m_2}{n_2} \imp L^B_A(m_1,n_1) \OR U^B_A(m_2,n_2))$.

This proves the theorem. \qed }

\defn An incidence-order-congruence geometry is \i{Archimedean} iff it
satisfies the axiom

6.2 $\forall A,B\ \exists n\ n\cdot A \longer B$.

\medskip\f
This corresponds to Hilbert's Archimedean axiom~V.

\theorem 6.5. For any Pythagorean substantial ordered field $\Cal R$, the
triple model $\IOCG(\Cal R)$ is Archimedean iff $\Cal R$ is.

\indentedlayout{

\proof

Consider any Pythagorean substantial ordered field $\Cal R \equiv \orf{}$.

\ind Construct the triple model $\IOCG(\Cal R)\equiv\iocgeom{}$.

\ind Consider any positive line segment $\seg ab$.

\iind For any positive integer $n$, define $b_n = a + \rat n(b-a)$,

\iind giving $b_1 = b$.

\iind Consider any $n$.

\iiind Then $a-b_n = -\rat n(b-a) \isosense -(b-a) = b_n-b_{n+1}$,

\iiind so $\B(a,b_n,b_{n+1})$.

\iiind Also, $\norm{b-a}^2 = \norm{b_{n+1}-b_n}^2$,

\iiind so $\seg ab \cong \seg{b_n}{b_{n+1}}$.

\iiind Thus $\seg a{b_n} + \seg ab \equiv \seg a{b_{n+1}}$.

\iind This shows that $\forall n\ \seg a{b_n} + \seg ab \equiv \seg a{b_{n+1}}$.

\iind Hence by induction $\forall n\ n\cdot\seg ab \equiv \seg a{b_n}$.

\ind This shows that $\forall^\# a,b\ \forall n\ n\cdot\seg ab \equiv \seg
a{b_n}$, where $b_n = a + \rat n(b-a)$.

\ind Suppose $\Cal R$ is Archimedean.

\iind Consider any positive line segments $A \equiv \seg ab$ and $B \equiv
\seg cd$.

\iiind Then $\norm{b-a}^2 > 0$.

\iiind Since $\Cal R$ is Archimedean choose $q:\Q$ such that $\rat q >
\frac{\norm{d-c}^2}{\norm{b-a}^2}$.

\iiind Choose $n$ such that $n^2 > q$.

\iiind Then $\norm{b_n-a}^2 = \rat{n^2}\norm{b-a}^2 > \norm{d-c}^2$,

\iiind so $n \cdot A \equiv \seg a{b_n} \longer B$,

\iiind so $\exists n\ n \cdot A \longer B$.

\iind This shows that $\forall A,B\ \exists n\ n \cdot A \longer B$,

\iind i.e., $\IOCG(\Cal R)$ is Archimedean.

\ind This shows that if $\Cal R$ is Archimedean then $\IOCG(\Cal R)$ is
Archimedean.

\ind Conversely suppose $\IOCG(\Cal R)$ is Archimedean.

\iind Consider any $x:\R$.

\iiind Then $0 < x \OR x < 1$.

\iiind Suppose $0 < x$.

\iiiind Choose points $a \equiv (0,0,0)$ and $b \equiv (1,0,0)$ and $c \equiv
(0,0,0)$ and $d \equiv (x,0,0)$.

\iiiind Then $a \apart b$ and $c \apart d$.

\iiiind Since $\IOCG(\Cal R)$ is Archimedean choose $n$ such that $n\cdot\seg
ab \longer \seg cd$.

\iiiind Recall that $n\cdot\seg ab \equiv \seg a{b_n}$, where $b_n = a +
\rat n(b-a) = (\rat n,0,0)$.

\iiiind Then $\rat n^2 = \norm{b_n-a}^2 > \norm{d-c}^2 = x^2$,

\iiiind so, since $n \ge 0$, this implies $\rat n > x$,

\iiiind so $\exists q:\Q\ x < \rat q$.

\iiind This shows that $0 < x \imp \exists q:\Q\ x < \rat q$.

\iiind It is immediate that $x < 1 \imp \exists q:\Q\ x < \rat q$.

\iiind Hence in either case $\exists q:\Q\ x < \rat q$.

\iind This shows that $\forall x:\R\ \exists q:\Q\ x < \rat q$, i.e., $\Cal R$
is Archimedean.

\ind This shows that if $\IOCG(\Cal R)$ is Archimedean then $\Cal R$ is
Archimedean.

This proves the theorem. \qed }

\theorem 6.6. In any Archimedean incidence-order-congruence geometry, for any
positive line segments $A,B$,

\item{(i)} $\exists m,n\ L^B_A(m,n)$,

\item{(ii)} $\exists m,n\ U^B_A(m,n)$,

\item{(iii)} $\forall m_1,n_1\ (L^B_A(m_1,n_1) \imp \exists m_2,n_2\
(\frac{m_2}{n_2} > \frac{m_1}{n_1} \and L^B_A(m_2,n_2)))$,

\item{(iv)} $\forall m_1,n_1\ (U^B_A(m_1,n_1) \imp \exists m_2,n_2\
(\frac{m_2}{n_2} < \frac{m_1}{n_1} \and U^B_A(m_2,n_2)))$.

\indentedlayout{

\proof

Consider any positive line segments $A,B$.

\ind (i)

\ind By axiom~6.2 choose $n$ such that $n\cdot B \longer A$.

\ind Then $L^B_A(1,n)$.

\ind Thus $\exists m,n\ L^B_A(m,n)$.

\medbreak

\ind (ii)

\ind By axiom~6.2 choose $m$ such that $m\cdot A \longer B$.

\ind Then $U^B_A(m,1)$.

\ind Thus $\exists m,n\ U^B_A(m,n)$.

\medbreak

\ind (iii)

\ind Consider any $m_1,n_1$ such that $L^B_A(m_1,n_1)$.

\iind Thus $m_1\cdot A \shorter n_1\cdot B$.

\iind By theorem~4.94(v) choose a positive line segment $C$ such that $m_1\cdot
A + C \cong n_1\cdot B$.

\iind By axiom~6.2 choose $k$ such that $k\cdot C \longer A$.

\iind Then
$$\eqqalign\quad{
(km_1+1)\cdot A
&\cong (km_1)\cdot A + A &\text{by theorem~4.98(i)}\cr
&\cong k\cdot(m_1\cdot A) + A &\text{by theorem~4.98(iii)}\cr
&\shorter k\cdot(m_1\cdot A) + k\cdot C &\text{by theorem~4.94(iv)}\cr
&\cong k\cdot(m_1\cdot A + C) &\text{by theorem~4.98(ii)}\cr
&\cong k\cdot(n_1\cdot B) &\text{by theorem~4.98(iv)}\cr
&\cong (kn_1)\cdot B &\text{by theorem~4.98(iii)}\cr
}$$

\iind so $L^B_A(km_1+1,kn_1)$,

\iind and $\frac{km_1+1}{kn_1} > \frac{m_1}{n_1}$,

\iind so $\exists m_2,n_2\ (\frac{m_2}{n_2} > \frac{m_1}{n_1} \and
L^B_A(m_2,n_2))$.

\ind This shows that $\forall m_1,n_1\ (L^B_A(m_1,n_1) \imp \exists m_2,n_2\
(\frac{m_2}{n_2} > \frac{m_1}{n_1} \and L^B_A(m_2,n_2)))$.

\medbreak

\ind (iv) follows from theorem~6.4(i) and part~(iii).

This proves the theorem. \qed }

\subhead{6.3. Archimedean length measurement}
Consider an arbitrary Archimedean incidence-order-congruence geometry
$\iocgeom{}$. We shall set up a theory of length measurement for this type of
geometry, independent of the concept of length measurement for Euclidean
incidence-order-congruence geometries defined in \S5.8.

Lengths will be measured by Dedekind reals rather than by directed vector ratios
(recall the representation of real numbers by Dedekind reals in \S0.19). The
ordered field of Dedekind reals is called $\Cal R_D \equiv \orf{_D}$. As usual
$\rat q$ is the Dedekind real number corresponding to the rational number $q$,
with $\rat 0 = 0$ and $\rat 1 = 1$. The variables $q,r,u,v$ range over rational
numbers. $\Q^{\le0}$ is the set of nonpositive rational numbers.

\theorem 6.7. For any positive line segments $A,B$,
$$ \bigl( \Q^{\le0}\cup\comp{\tfrac mn}{L^B_A(m,n)},
\comp{\tfrac mn}{U^B_A(m,n)} \bigr) $$
is a Dedekind real number.

\indentedlayout{

\proof

By theorem~6.4(iv) and theorem~6.6(iii), $\Q^{\le0}\cup\comp{\frac
mn}{L^B_A(m,n)}$ is an inhabited lower segment.

By theorem~6.6(ii,iv) and theorem~6.4(v), $\comp{\frac mn}{U^B_A(m,n)}$ is an
inhabited upper segment.

Hence, by theorem~6.4(vi,vii), $\bigl(\Q^{\le0}\cup\comp{\frac mn}{L^B_A(m,n)},
\comp{\frac mn}{U^B_A(m,n)}\bigr)$ is a Dedekind real. \qed }

\defn The \i{(Archimedean) length-measurement function} $M$ maps a pair of
positive line segments $A,B$ to the Dedekind real number
$$ M^B_A \equiv \bigl(\Q^{\le0}\cup\comp{\tfrac mn}{L^B_A(m,n)}, \comp{\tfrac
mn}{U^B_A(m,n)}\bigr). $$

\theorem 6.8.

\item{(i)} $\forall A,B\ \forall m,n\ (\medrat{\frac mn} < M^B_A \iff
L^B_A(m,n))$

\item{(ii)} $\forall A,B\ \forall m,n\ (\medrat{\frac mn} > M^B_A \iff
U^B_A(m,n))$

\indentedlayout{

\proof

These are immediate from the Dedekind real construction (see \S0.19). \qed }

\theorem 6.9.

\item{(i)} $\forall A,B\ M^B_A > 0$

\item{(ii)} $\forall A\ M^A_A = 1$

\item{(iii)} $\forall A,B,C\ (M^B_A < M^C_A \iff B \shorter C)$

\item{(iv)} $\forall A,B,C\ M^{B+C}_A = M^B_A + M^C_D$

\item{(v)} $\forall A,B\ \forall n:\Z^+\ M^{n\cdot B}_A = \rat n \, M^B_A$

\item{(vi)} $\forall A,B,C\ M^C_B M^B_A = M^C_A$

\item{(vii)} $\forall A,B\ M^B_A = \bigl( M^A_B \bigr)\inv$

\indentedlayout{

\proof

(i)

Consider any positive line segments $A,B$.

\ind Since $0 : \Q^{\le0}$, it follows that $0 < M^B_A$.

This shows that $\forall A,B\ M^B_A > 0$.

\medbreak

(ii)

Consider any positive line segment $A$.

\ind For all $m,n$, using theorem~6.8(i,ii) and theorem~4.98(v),
$$ \medrat{\tfrac mn} < M^A_A \iff L^A_A(m,n) \iff
m\cdot A \shorter n\cdot A \iff m < n \iff \tfrac mn < 1 \iff
\medrat{\tfrac mn} < 1, $$

\ind and in addition, for any rational $q \le 0$, we have $\rat q < M^A_A$ and
$\rat q < 1$,

\ind so $\forall q:\Q\ (\rat q < M^A_A \iff \rat q < 1)$,

\ind so, since $\Cal R_D$ is Archimedean, theorem~0.35(iv) gives $M^A_A = 1$.

This shows that $\forall A\ M^A_A = 1$.

\medbreak

(iv) (I shall prove (iv) before (iii).)

Consider any positive line segments $A,B,C$.

\ind Consider any $m,n$ such that $\medrat{\frac mn} < M^B_A + M^C_A$.

\iind Then
$$\eqalign{
\medrat{\tfrac mn} - M^C_A &< M^B_A, \cr
\medrat{\tfrac mn} - M^C_A &< \tfrac mn,
}\qquad\eqalign{
0 &< M^B_A, \cr
0 &< \medrat{\tfrac mn},
}$$

\iind so by theorem~0.35(iii) choose $m_1,n_1$ such that
$\medrat{\frac mn} - M^C_A, 0 < \medrat{\frac{m_1}{n_1}} <
M^B_A, \medrat{\frac mn}$.

\iind Then $M^C_A > \medrat{\frac mn} - \medrat{\frac{m_1}{n_1}} =
\medrat{\frac{m_2}{n_2}}$, where $m_2 =
mn_1-nm_1$ and $n_2 = nn_1$.

\iind (Note that $m_2 > 0$ since $\frac{m_1}{n_1} < \frac mn$.)

\iind By theorem~6.8(i) $L^B_A(m_1,n_1)$ and $L^C_A(m_2,n_2)$,

\iind so by theorem~6.4(ii) $L^B_A(nm_1,nn_1)$ and $L^C_A(mn_1-nm_1,nn_1)$,

\iind so $(nm_1)\cdot A \shorter (nn_1)\cdot B$ and $(mn_1-nm_1)\cdot A
\shorter (nn_1)\cdot C$,

\iind so by theorem~4.95(i) $(nm_1)\cdot A + (mn_1-nm_1)\cdot A \shorter
(nn_1)\cdot B + (nn_1)\cdot C$,

\iind so by theorem~4.98(i,ii) $(mn_1) \cdot A \shorter (nn_1)\cdot(B+C)$,

\iind so $L^{B+C}_A(mn_1,nn_1)$,

\iind so $\medrat{\frac mn} = \medrat{\frac{mn_1}{nn_1}} < M^{B+C}_A$.

\ind This shows that $\forall m,n\ (\medrat{\frac mn} < M^B_A + M^C_A \imp
\medrat{\frac mn} < M^{B+C}_A)$.

\ind By part~(i) $\forall q:\Q^{\le0}\ \rat q < M^{B+C}_A$.

\ind Hence $\forall q:\Q\ (\rat q < M^B_A + M^C_A \imp \rat q < M^{B+C}_A)$,

\ind so by theorem~0.35(iv) $M^B_A + M^C_A \le M^{B+C}_A$.

\ind Consider any rational $q$ such that $\rat q > M^B_A + M^C_A$.

\iind Then $q > 0$, so choose $m,n$ such that $\frac mn = q$.

\iind Then $\medrat{\frac mn} - M^C_A > M^B_A > 0$,

\iind so by theorem~0.35(iii) choose $m_1,n_1$ such that
$\medrat{\frac mn} - M^C_A > \medrat{\frac{m_1}{n_1}} > M^B_A$.

\iind Then $M^C_A < \medrat{\frac mn} - \medrat{\frac{m_1}{n_1}} =
\medrat{\frac{m_2}{n_2}}$, where
$m_2 = mn_1-nm_1$ and $n_2 = nn_1$.

\iind (Note that $m_2 > 0$ since $0 < M^C_A < \medrat{\frac mn} -
\medrat{\frac{m_1}{n_1}}$.)

\iind By theorem~6.8(i,ii) $U^B_A(m_1,n_1)$ and $U^C_A(m_2,n_2)$,

\iind so by theorem~6.4(iii) $U^B_A(nm_1,nn_1)$ and $U^C_A(mn_1-nm_1,nn_1)$,

\iind so $(nm_1)\cdot A \longer (nn_1)\cdot B$ and
$(mn_1-nm_1)\cdot A \longer (nn_1)\cdot C$,

\iind so by theorem~4.95(i) $(nm_1)\cdot A + (mn_1-nm_1)\cdot A
\longer (nn_1)\cdot B + (nn_1)\cdot C$,

\iind so by theorem~4.98(i,ii) $(mn_1)\cdot A \longer (nn_1)\cdot(B+C)$,

\iind so $U^{B+C}_A(mn_1,nn_1)$,

\iind so $\rat q = \medrat{\frac mn} = \medrat{\frac{mn_1}{nn_1}} > M^{B+C}_A$.

\ind This shows that $\forall q:\Q\ (\rat q > M^B_A + M^C_A \imp \rat q >
M^{B+C}_A)$,

\ind so by theorem~0.35(v) $M^{B+C}_A \le M^B_A + M^C_A$.

\ind Thus $M^{B+C}_A = M^B_A + M^C_A$.

This shows that $\forall A,B,C\ M^{B+C}_A = M^B_A + M^C_A$.

\medbreak

(iii)

Consider any positive line segments $A,B,C$ such that $M^B_A < M^C_A$.

\ind By theorem~0.35(iii) choose a rational number $q$ such that
$M^B_A < \rat q < M^C_A$.

\ind Since $0 < M^B_A$ choose $m,n$ such that $q = \frac mn$.

\ind Then by theorem~6.8(i,ii) $U^B_A(m,n)$ and $L^C_A(m,n)$,

\ind so $n\cdot B \shorter m\cdot A \shorter n\cdot C$,

\ind so by theorem~4.98(iv) $B \shorter C$.

This shows that $\forall A,B,C\ (M^B_A < M^C_A \imp B \shorter C)$.~(1)

Consequently $\forall A,B,C\ (B \cong C \imp M^B_A = M^C_A)$.~(2)

Consider any positive line segments $A,B,C$ such that $B \shorter C$.

\ind By theorem~4.94(v) choose a positive line segment $D$ such that
$B + D \cong C$.

\ind By part~(iv) and (2), $M^B_A + M^D_A = M^{B+D}_A = M^C_A$.

\ind But $M^D_A > 0$, so $M^B_A < M^C_A$.

This shows that $\forall A,B,C\ (B \shorter C \imp M^B_A < M^C_A)$.~(3)

By (1) and (3), $\forall A,B,C\ (M^B_A < M^C_A \iff B \shorter C)$.

\medbreak

(v) follows from part~(iv) by induction.

\medbreak

(vi)

Consider any positive line segments $A,B,C$.

\ind Consider any $m_1,n_1$ such that $\medrat{\frac{m_1}{n_1}} < M^C_B M^B_A$.

\iind Then since $M^B_A > 0$ this implies $\frac{\rat{m_1}}{\rat{n_1}\, M^B_A} <
M^C_B$.

\iind By theorem~0.35(iii) choose a rational number $r$ such that
$\frac{\rat{m_1}}{\rat{n_1}\, M^B_A} < \rat r < M^C_B$.

\iind Then $0 < r$, so choose $m_2,n_2$ such that $r = \frac{m_2}{n_2}$.

\iind Then $\medrat{\frac{m_1n_2}{n_1m_2}} < M^B_A$, so $L^B_A(m_1n_2,n_1m_2)$.

\iind Also $\medrat{\frac{n_1m_2}{n_1n_2}} = \medrat{\frac{m_2}{n_2}} < M^C_B$,
so $L^C_B(n_1m_2,n_1n_2)$.

\iind Thus $(m_1n_2) \cdot A \shorter (n_1m_2) \cdot B \shorter (n_1n_2) \cdot
C$,

\iind so $L^C_A(m_1n_2,n_1n_2)$,

\iind so $\medrat{\frac{m_1}{n_1}} = \medrat{\frac{m_1n_2}{n_1n_2}} < M^C_A$.

\ind This shows that $\forall m,n\ \bigl( \medrat{\frac{m_1}{n_1}} < M^C_B M^B_A
\imp \medrat{\frac{m_1}{n_1}} < M^C_A \bigr)$.

\ind By part~(i) $\forall q:\Q^{\le0}\ \rat q < M^C_A$.

\ind Hence $\forall q:\Q\ (\rat q < M^C_B M^B_A \imp \rat q < M^C_A)$,

\ind so by theorem~0.35(iv) $M^C_B M^B_A \le M^C_A$.

\ind Similarly $\forall m_1,n_1\ \bigl( \medrat{\frac{m_1}{n_1}} > M^C_B M^B_A
\imp \medrat{\frac{m_1}{n_1}} > M^C_B M^B_A \bigr)$,

\ind so $\forall q:\Q\ (\rat q > M^C_B M^B_A \imp \rat q > M^C_A)$,

\ind so by theorem~0.35(v) $M^C_A \le M^C_B M^B_A$.

\ind Thus $M^C_B M^B_A = M^C_A$.

This shows that $\forall A,B,C\ M^C_B M^B_A = M^C_A$.

\medbreak

(vii)

Consider any positive line segments $A,B$.

\ind By parts~(vi,ii) $M^A_B M^B_A = M^A_A = 1$,

\ind so $M^B_A = \bigl( M^A_B \bigr)\inv$.

This shows that $\forall A,B\ M^B_A = \bigl( M^A_B \bigr)\inv$. \qed }

\theorem 6.10. In a triple model, $\IOCG(\Cal R)$, where $\Cal R$ is an
Archimedean and Pythagorean substantial ordered field, for any positive
line segments $A \equiv \seg ab$ and $B \equiv \seg cd$, $M^B_A =
\frac{\norm{d-c}}{\norm{b-a}}$.

\indentedlayout{

\proof

For any positive integers $m,n$,
$$\eqqalign\quad{
\medrat{\tfrac mn} > M^B_A &\iff U^B_A(m,n)
\iff m\cdot A \longer n\cdot B &\cr
&\iff \norm{m\cdot A} > \norm{n\cdot B} &\text{by theorem~4.144(i)} \cr
&\iff \rat m \, \norm A > \rat n \, \norm B &\text{by theorem~4.144(iii)} \cr
&\iff \medrat{\tfrac mn} > \tfrac{\norm{d-c}}{\norm{b-a}}. &\cr
}$$

Since $M^B_A, \frac{\norm{d-c}}{\norm{b-a}} > 0$ this implies $\forall q:\Q\
(\rat q > M^B_A \iff \rat q > \frac{\norm{d-c}}{\norm{b-a}})$.

Hence by theorem~0.35(v) $M^B_A = \frac{\norm{d-c}}{\norm{b-a}}$. \qed }

\subhead{6.4. Relation between length-measurement and the oag $\Cal P_{0,1}(l)$}
Here we relate the length-measurement function $M$, just defined for Archimedean
incidence-order-congruence geometries, to the ordered abelian group structure
$\Cal P_{0,1}(l)$, defined on the points of a line $l$ for any
incidence-order-congruence geometry in \S4.13.

Recall that $\Cal P_{0,1}(l)$ is defined in terms of two separate points $0,1
\from l$. There is an induced oag monomorphism $\rat\cdot:\Cal D\to\Cal
P_{0,1}(l)$, defined on the oag of dyadic rational numbers $\Cal D$.

We are not assuming that the geometry is Euclidean.

\theorem 6.11. For any incidence-order-congruence geometry $\G$, and any line
$l$ in $\G$ and separate points $0,1 \from l$, $\Cal P_{0,1}(l)$ is Archimedean
iff $\G$ is Archimedean.

\indentedlayout{

\proof

Suppose $\Cal P_{0,1}(l)$ is Archimedean (as an ordered abelian group).

\ind Consider any positive line segments $A,B$.

\iind Choose points $a,c \from l$.

\iind By theorem~4.9(i) choose a point $b$ such that $\T(0,1,a,b)$ and
$A \cong \seg ab$,

\iind and a point $d$ such that $\T(0,1,c,d)$ and $B \cong
\seg cd$.

\iind Then $b,d \in l$ and $a < b$ and $c < d$,

\iind so $0 < b-a$ and $0 < d-c$,

\iind so by Archimedean condition~(a) choose a dyadic rational $q>0$ such
that $\rat q < b-a$.

\iind By Archimedean condition~(b) choose a dyadic rational $r$ such that
$d-c < \rat r$.

\iind Choose $n:\Z^+$ such that $n > \frac rq$, thus giving $\rat r < \rat{nq}$.

\iind By theorem~4.109(v) and theorem~4.108(iv), $\seg 0{\rat q} \shorter \seg
0{(b-a)} \cong \seg ab$,

\iind so
$$\eqqalign\quad{
B &\cong \seg cd \cong \seg 0{(d-c)} &\text{by theorem~4.108(iv)} \cr
&\shorter \seg 0{\rat r}
\shorter \seg 0{\rat{nq}} &\text{by theorem~4.109(v)} \cr
&\cong n \cdot \seg 0{\rat q} &\text{by theorem~4.113} \cr
&\shorter n \cdot \seg ab \cong n \cdot A &\text{by theorem~4.98(iv).} \cr
}$$

\iind Thus $\exists n:\Z^+\ B \shorter n \cdot A$.

\ind This shows that $\forall A,B\ \exists n:\Z^+\ B \shorter n \cdot A$.

\ind i.e., $\G$ is Archimedean.

This shows that if $\Cal P_{0,1}(l)$ is Archimedean then $\G$ is Archimedean.

Conversely suppose that $\G$ is Archimedean.

\ind Consider any dyadic rational $q$ and any point $a\from l$ such that $\rat
q < a$.

\iind Since $\G$ is Archimedean choose $n:\Z^+$ such that $n \cdot \seg{\rat q}
a \longer \seg 01$.

\iind Choose $k:\Z^+$ such that $2^k > n$.

\iind Choose the dyadic rational $r = q + \frac1{2^k}$.

\iind Then $r > q$,

\iind and
$$\eqqalign\quad{
n \cdot \seg 0{\medrat{\tfrac1{2^k}}}
&\shorter 2^k \cdot \seg 0{\medrat{\tfrac1{2^k}}} &\text{by theorem~4.98(v)} \cr
&\cong \seg 01 &\text{by theorem~4.113} \cr
&\shorter n \cdot \seg{\rat q}a, &\cr
}$$

\iind so, by theorem~4.98(iv) and theorem~4.108(iv), $\seg
0{\medrat{\tfrac1{2^k}}} \shorter \seg{\rat q}a \cong \seg 0{(a - \rat q)}$,

\iind so by theorem~4.109(v) $\medrat{\tfrac1{2^k}} < a - \rat q$,

\iind so $\rat r = \rat q + \medrat{\tfrac1{2^k}} < a$.

\iind Thus $\exists r\from\D\ (q < r \and \rat r < a)$.

\ind This shows that $\forall q:\D\ \forall a\from l\ (\rat
q < a \imp \exists r\from\D\ (q < r \and \rat r < a))$.

\ind Consider any point $a \in l$.

\iind Then $0 < a \OR a < 1$.

\iind If $a < 1$ then we immediately have $\exists q:\D\ a < \rat q$.

\iind Suppose $0 < a$.

\iiind Since $\G$ is Archimedean choose $n:\Z^+$ such that $n \cdot \seg 01
\longer \seg 0a$.

\iiind By theorem~4.113 $\seg 0{\rat n} \cong n \cdot \seg 01 \longer \seg
0a$.

\iiind Also, since $\rat\cdot$ is an order monomorphism, $0 < \rat n$.

\iiind Then by theorem~4.109(v) $a < \rat n$.

\iiind Thus $\exists q:\D\ a < \rat q$.

\iind This shows that $0 < a \imp \exists q:\D\ a < \rat q$.

\iind Thus in both cases $\exists q:\D\ a < \rat q$.

\ind This shows that $\forall a\from l\ \exists q:\D\ a < \rat q$.

\ind Thus the oag $\Cal P_{0,1}(l)$ satisfies the two conditions to be
Archimedean.

This shows that if $\G$ is Archimedean then $\Cal P_{0,1}(l)$ is Archimedean.

This proves the theorem. \qed }

\theorem 6.12. In any Archimedean incidence-order-congruence geometry, for any
line $l$ and any positive line segment $A$,

\item{(i)} $\forall a,b,c,d\from l\ (\T(a,b,c,d) \imp (M^{\seg ab}_A = M^{\seg
cd}_A \iff b-a = d-c))$

\item{(ii)} $\forall a,b,c,d\from l\ (a < b \and c < d \imp (M^{\seg ab}_A <
M^{\seg cd}_A \iff b-a < d-c))$

\item{(iii)} $\forall a,b,c,d,e,f\from l\ (\T(a,b,c,d) \and \T(a,b,e,f) \imp
\newline
(M^{\seg ab}_A + M^{\seg cd}_A = M^{\seg ef}_A \iff (b-a)+(d-c) = f-e))$

\medskip\f
where $M$ is the Archimedean length-measurement function.

\indentedlayout{

\proof

Consider any line $l$ and any positive line segment $A$.

\ind (i)

\ind For any points $a,b,c,d\from l$ such that $\T(a,b,c,d)$,
$$\eqqalign\quad{
M^{\seg ab}_A = M^{\seg cd}_A
&\iff \seg ab \cong \seg cd &\text{by theorem~6.9(iii)} \cr
&\iff b-a = d-c &\text{by theorem~4.111(ii).} \cr
}$$

\medbreak

\ind (ii)

\ind For any points $a,b,c,d\from l$ such that $a < b$ and $c < d$,
$$\eqqalign\quad{
M^{\seg ab}_A < M^{\seg cd}_A
&\iff \seg ab \shorter \seg cd &\text{by theorem~6.9(iii)} \cr
&\iff b-a < d-c &\text{by theorem~4.111(i).} \cr
}$$

\medbreak

\ind (iii)

\ind For any points $a,b,c,d,e,f\from l$ such that $\T(a,b,c,d)$ and
$\T(a,b,e,f)$,
$$\eqqalign\quad{
M^{\seg ab}_A + M^{\seg cd}_A = M^{\seg ef}_A
&\iff M^{\seg ab+\seg cd}_A = M^{\seg ef}_A
&\text{by theorem~6.9(iv)} \cr
&\iff\seg ab+\seg cd \cong \seg ef
&\text{by theorem~6.9(iii)} \cr
&\iff (b-a)+(d-c) = f-e &\text{by theorem~4.111(iii).} \cr
}$$

This proves the theorem. \qed }

\subhead{6.5. Relation between Euclidean and Archimedean length-measurement}
Here we relate the theory of length measurement set up in \S5.8 for Euclidean
incidence-order-congruence geometries to the theory of length measurement set up
in \S6.2 for Archimedean incidence-order-congruence geometries. Note from
theorem~5.43 and theorem~6.9 that the Euclidean and Archimedean
length-measure\-ment functions have identical properties.

\theorem 6.13. In any Euclidean incidence-order-congruence geometry,

\item{(i)} $\forall\u,\v\ (\u \isosense \v \imp \forall m,n\ (n\v-m\u \isosense
\u \iff m\cdot\mod\u \shorter n\cdot\mod\v))$

\item{(ii)} $\forall\u,\v\ (\u \isosense \v \imp \forall m,n\ (m\u-n\v \isosense
\u \iff m\cdot\mod\u \longer n\cdot\mod\v))$

\item{(iii)} the Archimedean axioms~6.1 and 6.2 are equivalent.

\indentedlayout{

\proof

(i)

Consider any vectors $\u,\v$ such that $\u \isosense \v$.

\ind Choose points $a,b,c$ such that $\u = \vec ab$ and $\v = \vec ac$ and
$b \sim_a c$.

\ind Then $c \in ab$.

\ind Consider any positive integers $m,n$.

\iind By theorem~3.25(i) choose the points $d,e$ such that $m\cdot\vec ab = \vec
ad$ and $n\cdot\vec ac = \vec ae$.

\iind Then by theorem~3.29(ix) $d,e \in ab$,

\iind and by theorem~3.31(viii) $\vec ad \isosense \vec ab \isosense \vec ac
\isosense ae$,

\iind so $d \sim_a e$,

\iind and $\vec de = \vec ae - \vec ad = n\cdot\vec ac - m\cdot\vec ab = n\v -
m\u$.

\iind Thus
$$\eqqalign{\hskip-63pt}{
n\v-m\u \isosense \u
&\iff \vec de \isosense \vec ab
\iff \vec de \isosense \vec ad
\iff \vec ad \isosense \vec de &\cr
&\iff \B(a,d,e) &\text{by theorem~3.31(iv)} \cr
&\iff \seg ad \shorter \seg ae &\text{by theorem~4.3(ii,v)} \cr
&\iff m\cdot\seg ab \shorter n\cdot\seg ac
&\text{by theorem~5.27(iii), theorem~5.28(iii)} \cr
}$$

\ind This shows that $\forall m,n\ (n\v-m\u \isosense \u \iff m\cdot\mod\u
\shorter n\cdot\mod\v)$.

This shows that $\forall\u,\v\ (\u \isosense \v \imp \forall m,n\ (n\v-m\u
\isosense \u \iff m\cdot\mod\u \shorter n\cdot\mod\v))$.

\medbreak

(ii)

Swapping variables $\u,m \leftrightarrow \v,n$ in part~(i) gives \newline
$\forall\v,\u\ (\v \isosense \u \imp \forall n,m\ (m\u-n\v \isosense \v \iff
n\cdot\mod\v \shorter m\cdot\mod\u))$,

which is equivalent to $\forall\u,\v\ (\u \isosense \v \imp \forall m,n\
(m\u-n\v \isosense \u \iff m\cdot\mod\u \longer n\cdot\mod\v))$.

\medbreak

(iii)

Consider any Euclidean incidence-order-congruence geometry.

\ind Assume axiom~6.1.

\iind Consider any positive line segments $A,B$.

\iiind Choose separate points $a,d$.

\iiind By axiom~4.2 choose a point $b$ such that $\B(d,a,b)$ and $A \cong
\seg ab$,

\iiind and choose a point $c$ such that $\B(d,a,c)$ and $B \cong \seg ac$.

\iiind Then $b \sim_a c$, so $\vec ab \isosense \vec ac$,

\iiind so by axiom~6.1 choose $n$ such that $n\cdot\vec ab - \vec ac \isosense
\vec ab$.

\iiind Then by part~(ii) $n\cdot\seg ab \longer \seg ac$, i.e., $n\cdot A
\longer B$.

\iiind Thus $\exists n\ n\cdot A \longer B$.

\iind This shows that $\forall A,B\ \exists n\ n\cdot A \longer B$,
which is axiom~6.2.

\ind This shows that axiom~6.1 $\imp$ axiom~6.2.

\ind Conversely assume axiom~6.2.

\iind Consider any vectors $\u,\v$ such that $\u \isosense \v$.

\iiind Then $\u,\v \apart \0$,

\iiind so by axiom~6.2 choose $n$ such that $n\cdot\mod\u \longer \mod\v$.

\iiind Then by part~(ii) $n\u - \v \isosense \u$.

\iiind Thus $\exists n\ n\u - \v \isosense \u$.

\iind This shows that $\forall\u,\v\ (\u \isosense \v \imp \exists n\ n\u - \v
\isosense \u)$, which is axiom~6.1.

\ind This shows that axiom~6.2 $\imp$ axiom~6.1.

This proves the theorem. \qed }

\theorem 6.14. In any Archimedean Euclidean incidence-order-congruence geometry,

\item{(i)} $\forall\u,\v,\x,\y\ (\propB\u\v\x\y \iff ((\u \isosense \v \and \x
\isosense \y) \OR (-\u \isosense \v \and -\x \isosense \y)) \and
M^{\mod\u}_{\mod\v} = M^{\mod\x}_{\mod\y})$

\item{(ii)} $\forall\u,\v,\x,\y\ (\u \isosense \v \and \x \isosense \y \imp
((\u,\v) < (\x,\y) \iff M^{\mod\u}_{\mod\v} < M^{\mod\x}_{\mod\y}))$ \quad
(using the ordering on vector ratios)

\medskip\f
where $M$ is the Archimedean length-measurement function.

\indentedlayout{

\proof

(i, left to right)

Consider any vectors $\u,\v,\x,\y$ such that $\propB\u\v\x\y$.

\ind By theorem~3.35(ii) $\u \propto \v$,

\ind so by theorem~3.32(viii) $\u \isosense \v \OR -\u \isosense \v$.

\ind If $\u \isosense \v$ then by theorem~3.35(v) $\x \isosense \y$,

\ind whereas if $-\u \isosense \v$ then by theorem~3.36(v)
$\propB{(-\u)}\v{(-\x)}\y$ so by theorem~3.35(v) $-\x \isosense \y$.

\ind Thus $(\u \isosense \v \and \x \isosense \y) \OR (-\u \isosense \v
\and -\x \isosense \y)$.

\ind Consider any positive integers $m,n$.

\iind By theorem~3.36(v) $\propB{(n\u)}{(m\v)}{(n\x)}{(m\y)}$,

\iind so by theorem~5.32(vi) $\mod{n\u} \shorter \mod{m\v} \iff \mod{n\x}
\shorter \mod{m\y}$,

\iind i.e., $n\mod\u \shorter m\mod\v \iff n\mod\x \shorter m\mod\y$,

\iind i.e., $U^{\mod\u}_{\mod\v}(m,n) \iff U^{\mod\x}_{\mod\y}(m,n)$,

\iind so by theorem~6.8(ii) $\medrat{\frac mn} > M^{\mod\u}_{\mod\v} \iff
\medrat{\frac mn} >
M^{\mod\x}_{\mod\y}$.

\ind This shows that $\forall m,n:\Z^+\ \bigl( \medrat{\frac mn} >
M^{\mod\u}_{\mod\v} \iff \medrat{\frac mn} > M^{\mod\x}_{\mod\y} \bigr)$.

\ind Hence, since $M^{\mod\u}_{\mod\v},M^{\mod\x}_{\mod\y} > 0$, this gives
$\forall q:\Q\ (\rat q > M^{\mod\u}_{\mod\v} \iff \rat q >
M^{\mod\x}_{\mod\y})$,

\ind so by theorem~0.35(v) $M^{\mod\u}_{\mod\v} = M^{\mod\x}_{\mod\y}$.

This shows that $\forall\u,\v,\x,\y\ (\propB\u\v\x\y \imp ((\u \isosense \v \and
\x \isosense \y) \OR (-\u \isosense \v \and -\x \isosense \y)) \and
M^{\mod\u}_{\mod\v} = M^{\mod\x}_{\mod\y})$.

\medbreak

(ii)

Consider any vectors $\u,\v,\x,\y$ such that $\u \isosense \v$ and $\x \isosense
\y$.

\ind Then $\v \apart \0$ and $\x \propto \y$,

\ind so by theorem~3.35(i,vii) choose the vector $\x'$ such that
$\propB\x\y{\x'}\v$.

\ind Then by theorem~3.35(v) $\x' \isosense \v$,

\ind so $(\x,\y) = (\x',\v)$ (as vector ratios).

\ind By part~(i, left to right) $M^{\mod\x}_{\mod\y} = M^{\mod{\x'}}_{\mod\v}$.

\ind Then
$$\eqqalign\quad{
M^{\mod\u}_{\mod\v} < M^{\mod\x}_{\mod\y}
&\iff M^{\mod\u}_{\mod\v} < M^{\mod{\x'}}_{\mod\v} &\cr
&\iff \mod\u \shorter \mod{\x'} &\text{by theorem~6.9(iii)}\cr
&\iff (\u,\v) < (\x',\v) &\text{by theorem~5.32(v)}\cr
&\iff (\u,\v) < (\x,\y). &\cr
}$$

This shows that $\forall\u,\v,\x,\y\ (\u \isosense \v \and \x \isosense \y \imp
((\u,\v) < (\x,\y) \iff M^{\mod\u}_{\mod\v} < M^{\mod\x}_{\mod\y}))$.

\medbreak

(i, right to left)

Consider any vectors $\u,\v,\x,\y$ such that $\u \isosense \v$ and $\x \isosense
\y$ and $M^{\mod\u}_{\mod\v} = M^{\mod\x}_{\mod\y}$.

\ind By part~(ii) $(\u,\v) = (\x,\y)$,

\ind i.e., $\propB\u\v\x\y$.

This shows that $\forall\u,\v,\x,\y\ (\u \isosense \v \and \x \isosense \y \and
M^{\mod\u}_{\mod\v} = M^{\mod\x}_{\mod\y} \imp \propB\u\v\x\y)$.

Consider any vectors $\u,\v,\x,\y$ such that $-\u \isosense \v$ and $-\x
\isosense \y$ and $M^{\mod\u}_{\mod\v} = M^{\mod\x}_{\mod\y}$.

\ind Then $M^{\mod{-\u}}_{\mod\v} = M^{\mod{-\x}}_{\mod\y}$,

\ind so by part~(ii) $(-\u,\v) = (-\x,\y)$,

\ind i.e., $\propB{(-\u)}\v{(-\x)}\y$,

\ind so by theorem~3.36(v) $\propB\u\v\x\y$.

This shows that $\forall\u,\v,\x,\y\ (-\u \isosense \v \and -\x \isosense \y
\and M^{\mod\u}_{\mod\v} = M^{\mod\x}_{\mod\y} \imp \propB\u\v\y\x)$.

Thus $\forall\u,\v,\x,\y\ (((\u \isosense \v \and \x \isosense \y) \OR (-\u
\isosense \v \and -\x \isosense \y)) \and M^{\mod\u}_{\mod\v} =
M^{\mod\x}_{\mod\y} \imp \propB\u\v\x\y)$. \qed }

\theorem 6.15. In any Archimedean Euclidean incidence-order-congruence
geometry,

\item{(i)} there is a unique ordered field monomorphism $\alpha:\DVR\to\Cal
R_D$,

\item{(ii)} $\alpha \circ \overline M = M$, where $\overline M$ is the
Euclidean length-measurement function and $M$ is the Archimedean
length-measurement function.

\indentedlayout{

\proof

(i)

By theorem~5.41 the ordered division algebra $\DVR$ is an ordered field.

Since the geometry is Archimedean theorem~6.2 tells us that $\DVR$ is also
Archimedean.

Since $\Cal R_D$ is Archimedean and maximum-complete (see theorem~0.40), there
is a unique ordered field monomorphism $\alpha:\DVR\to\Cal R_D$.

\medbreak

(ii)

Consider any positive line segments $A,B$.

\ind Now $\overline M{}^B_A \equiv +(\v,\u)$, where the vectors $\u,\v$ are
chosen such that $\mod\u \cong A$ and $\mod\v \cong B$ and $\u \isosense \v$.

\ind Then
$$\eqqalign\quad{
\forall m,n\ \bigl(\,
\medrat{\tfrac mn}' < \overline M{}^B_A
&\iff \medrat{\tfrac mn}' < +(\v, \u) &\cr
&\iff n\v - m\u \isosense \u &\text{by theorem~3.52(i)} \cr
&\iff m\cdot A \shorter n\cdot B &\text{by theorem~6.13(i)} \cr
&\iff \medrat{\tfrac mn} < M^B_A \,\bigr) &\text{by theorem~6.8(i),} \cr
}$$
using the induced monomorphisms $\rat{\cdot}':\Cal Q \to \DVR$ and $\rat{\cdot}:
\Cal Q \to \Cal R_D$ of the rationals $\Cal Q$ into the ordered fields $\DVR$
and $\Cal R_D$ (see theorem~0.31).

\ind For any nonpositive rational $q$ we have $\rat q' < \overline M{}^B_A$ and
$\rat q < M^B_A$.

\ind Hence $\forall q\ (\rat q' < \overline M{}^B_A \iff \rat q < M^B_A)$.

\ind By theorem~0.32 $\alpha \circ \rat\cdot' = \rat\cdot$.

\ind Hence $\forall q\ (\rat q < \alpha(\overline M{}^B_A) \iff \alpha(\rat q')
< \alpha(\overline M{}^B_A) \iff \rat q' < \overline M{}^B_A \iff \rat q <
M^B_A)$,

\ind so by theorem~0.35(iv) $\alpha(\overline M{}^B_A) = M^B_A$.

This shows that $\alpha \circ \overline M = M$. \qed }

\bigbreak\f
However, it is of interest to construct the monomorphism $\alpha$ explicitly.
This is done as follows.

\defn In an Archimedean Euclidean incidence-order-congruence geometry, define a
function $\alpha_0:VR \to \R_D^+$ by
$$ \forall(\u,\v):VR\ \alpha_0(\u,\v) \equiv M^{\mod\u}_{\mod\v} $$
where $M$ is the Archimedean length-measurement function.

For present purposes I shall use the variables $U,V,X,Y$ to range over vector
ratios, reserving the variables $A,B$ for positive line segments.

\theorem 6.16. In any Archimedean Euclidean incidence-order-congruence
geometry,

\item{(i)} $\forall U,V:VR\ (\alpha_0(U) < \alpha_0(V) \iff U < V)$

\item{(ii)} $\forall U,V:VR\ \alpha_0(U+V) = \alpha_0(U)+\alpha_0(V)$

\item{(iii)} $\forall U,V:VR\ \alpha_0(UV) = \alpha_0(U)\alpha_0(V)$

\indentedlayout{

\proof

(i)

For any vector ratios $U \equiv (\u,\v)$ and $V \equiv (\x,\y)$,
$$\eqqalign\quad{
\alpha_0(U) < \alpha_0(V)
&\iff M^{\mod\u}_{\mod\v} < M^{\mod\x}_{\mod\y} &\cr
&\iff (\u,\v) < (\x,\y) &\text{by theorem~6.14(ii).} \cr
}$$

\medbreak

(ii)

Consider any vector ratios $U \equiv (\u,\v)$ and $V \equiv (\x,\y)$.

\ind Then $\v \apart \0$,

\ind so by theorem~3.38(iii) choose the vector $\x'$ such that $\x' \isosense
\v$ and $(\x,\y) = (\x',\v)$.

\ind Then $\u \isosense \v \isosense \x'$ and $\propB\x\y{\x'}\v$,

\ind and by theorem~3.39(iii,ii) $(\u,\v)+(\x,\y) = (\u,\v)+(\x',\v) =
(\u+\x',\v)$.

\ind So
$$\eqqalign\quad{
\alpha_0(U+V)
&= \alpha_0(\u+\x',\v)
\equiv M^{\mod{\u+\x'}}_{\mod\v} &\cr
&= M^{\mod\u+\mod{\x'}}_{\mod\v} &\text{by theorem~5.28(ii)} \cr
&= M^{\mod\u}_{\mod\v} + M^{\mod{\x'}}_{\mod\v} &\text{by theorem~6.9(iv)} \cr
&= M^{\mod\u}_{\mod\v} + M^{\mod\x}_{\mod\y} &\text{by theorem~6.14(i)} \cr
&\equiv \alpha_0(U)+\alpha_0(V). &\cr
}$$

This shows that $\forall U,V:VR\ \alpha_0(U+V) = \alpha_0(U)+\alpha_0(V)$.

\medbreak

(iii)

Consider any vector ratios $U \equiv (\u,\v)$ and $V \equiv (\x,\y)$.

\ind Then $\x \apart \0$,

\ind so by theorem~3.38(iii) choose the vector $\u'$ such that $\u' \isosense
\x$ and $(\u,\v) = (\u',\x)$.

\ind Then $\propB\u\v{\u'}\x$,

\ind so by definition $(\u,\v) \times (\x,\y) \equiv (\u',\y)$.

\ind So
$$\eqqalign\quad{
\alpha_0(UV)
&\equiv \alpha_0(\u',\y)
\equiv M^{\mod{\u'}}_{\mod\y} &\cr
&= M^{\mod{\u'}}_{\mod\x} M^{\mod\x}_{\mod\y}
&\text{by theorem~6.9(vi)} \cr
&= M^{\mod\u}_{\mod\v} M^{\mod\x}_{\mod\y} &\text{by theorem~6.14(i)} \cr
&\equiv \alpha_0(U)\alpha_0(V). &\cr
}$$

This shows that $\forall U,V:VR\ \alpha_0(UV) = \alpha_0(U)\alpha_0(V)$. \qed }

\defn In any Archimedean Euclidean incidence-order-congruence geometry, define a
function $\alpha:DVR\to\R_D$ by
$$ \forall(U,V):DVR\ \alpha(U,V) = \alpha_0(U)-\alpha_0(V). $$

\theorem 6.17. In any Archimedean Euclidean incidence-order-congruence geometry,

\item{(i)} $\alpha:\DVR\to\Cal R_D$ is an ordered field monomorphism,

\item{(ii)} $\forall U:VR\ \alpha(+U) = \alpha_0(U)$,

\item{(iii)} $\alpha \circ \overline M = M$, where $\overline M$ is the
Euclidean length-measurement function and $M$ is the Archimedean
length-measurement function.

\indentedlayout{

\proof

(i)

Consider any directed vector ratios, $x \equiv (U,V)$ and $y \equiv (X,Y)$.

\ind By theorem~6.16(ii,i)
$\alpha(U,V) < \alpha(X,Y) \iff \alpha_0(U)-\alpha_0(V) <
\alpha_0(X)-\alpha_0(Y) \iff \alpha_0(U)+\alpha_0(Y) < \alpha_0(V)+\alpha_0(X)
\iff \alpha_0(U+Y) < \alpha_0(V+X) \iff U+Y < V+X \iff (U,V) < (X,Y)$.

This shows that $\forall x,y:DVR\ (\alpha(x) < \alpha(y) \iff x < y)$.

\smallbreak

Consider any directed vector ratios, $x \equiv (U,V)$ and $y \equiv (X,Y)$.

\ind By theorem~6.16(ii)
$\alpha((U,V)+(X,Y)) \equiv \alpha(U+X,V+Y) \equiv \alpha_0(U+X) - \alpha_0(V+Y)
= \alpha_0(U)+\alpha_0(X) - \alpha_0(V)-\alpha_0(Y) = \alpha(U,V) +
\alpha(X,Y)$.

This shows that $\forall x,y:DVR\ \alpha(x+y) = \alpha(x) + \alpha(y)$.

\smallbreak

Consider any directed vector ratios, $x \equiv (U,V)$ and $y \equiv (X,Y)$.

\ind By theorem~6.16(ii,iii)
$$\eqalign{
\alpha((U,V)\times(X,Y))
&\equiv \alpha(UX+VY, UY+VX) \cr
&\equiv \alpha_0(UX+VY) - \alpha_0(UY+VX) \cr
&= \alpha_0(U)\alpha_0(X)+\alpha_0(V)\alpha_0(Y) -
\alpha_0(U)\alpha_0(Y)-\alpha_0(V)\alpha_0(X) \cr
&= (\alpha_0(U)-\alpha_0(V))(\alpha_0(X)-\alpha_0(Y))
\equiv \alpha(U,V) \alpha(X,Y).
}$$

This shows that $\forall x,y:DVR\ \alpha(xy) = \alpha(x)\alpha(y)$.

\smallbreak

Thus $\alpha:\DVR\to\Cal R_D$ is a monomorphism of ordered fields.

\medbreak

(ii)

Consider any vector ratio $U$.

\ind By definition $+U \equiv (U+V,V)$, for some vector ratio $V$.

\ind So by theorem~6.16(ii) $\alpha(+U) \equiv \alpha_0(U+V) - \alpha_0(V) =
\alpha_0(U)$.

This shows that $\forall U:VR\ \alpha(+U) = \alpha_0(U)$.

\medbreak

(iii)

Consider any positive line segments $A,B$.

\ind Then $\overline M{}^B_A \equiv +(\v,\u)$, where the vectors $\u,\v$ are
chosen such that $\mod\u \cong A$ and $\mod\v \cong B$ and $\u \isosense \v$,

\ind so by part~(ii) and theorem~6.9(iii,vii) $\alpha(\overline M{}^B_A)
\equiv \alpha(+(\v,\u))
= \alpha_0(\v,\u) \equiv M^{\mod\v}_{\mod\u} = M^B_A$.

This shows that $\forall A,B\ \alpha(\overline M{}^B_A) = M^B_A$,

i.e., $\alpha \circ \overline M = M$. \qed }

\newpage

\ifx\globalsisloaded\relax\else
\let\globalsisloaded=\relax\fi

\def\runninghead{\S7: Homomorphisms and the completeness axiom}

\head{Chapter 7: Homomorphisms and the Completeness Axiom}

\bigbreak\f
\S7.1. Homomorphisms, monomorphisms, isomorphisms of geometries
 
\f
\S7.2. Properties preserved by homomorphisms and monomorphisms
 
\f
\S7.3. Subgeometries
 
\f
\S7.4. Monomorphisms and isomorphisms from a geometry to a triple model
 
\f
\S7.5. Induced monomorphisms between ordered fields and between geometries
 
\f
\S7.6. The completeness axiom

\subhead{7.1. Homomorphisms, monomorphisms, isomorphisms of geometries}
I shall sometimes abbreviate \ic{incidence geometry} to \ic{i-geometry}, and
\ic{incidence-order geometry} to \ic{io-geometry}, and
\ic{incidence-order-congruence geometry} to \ic{ioc-geometry}.

\medbreak\f
First consider incidence geometries $\G_1 \equiv \igeom{_1}$ and $\G_2 \equiv
\igeom{_2}$.

\defn A \i{homomorphism} $f:\G_1\to\G_2$ of incidence geometries is a function
$f:\P_1\cup\L_1\cup\Pl_1\to\P_2\cup\L_2\cup\Pl_2$ such that

\blob $f(\P_1)\subseteq\P_2 \and f(\L_1)\subseteq \L_2 \and
f(\Pl_1)\subseteq \Pl_2$,

\blob $f$ respects apartness,

\blob $\forall a:\P_1\ \forall l:\L_1\ (f(a) \out_2 f(l) \imp a \out_1
l)$,

\blob $\forall a:\P_1\ \forall P:\Pl_1\ (f(a) \out_2 f(P) \imp a \out_1
P)$.

\defn A \i{monomorphism} of incidence geometries is a positively injective
homomorphism.

\defn An \i{isomorphism} of incidence geometries is a positively bijective
homomorphism.

\medbreak\f
I shall sometimes abbreviate \ic{homomorphism of incidence geometries} to
\ic{i-homo\-morph\-ism}, \ic{monomorphism of incidence geometries} to
\ic{i-monomorphism}, and \ic{isomorphism of incidence geometries} to
\ic{i-isomorphism}.

\medbreak\f
I shall usually simplify notation in theorems and proofs (but not in
definitions) by omitting the 1 and 2 subscripts on relation symbols where it is
unambiguous.

\theorem 7.1. A function $f:\P_1\cup\L_1\cup\Pl_1\to\P_2\cup\L_2\cup\Pl_2$ is
an i-monomorphism iff it satisfies the conditions

\item{(a)} $f(\P_1)\subseteq\P_2 \and f(\L_1)\subseteq \L_2 \and
f(\Pl_1)\subseteq \Pl_2$,

\item{(b)} $\forall a:\P_1\ \forall l:\L_1\ (f(a) \out f(l) \iff a \out l)$,

\item{(c)} $\forall a:\P_1\ \forall P:\Pl_1\ (f(a) \out f(P) \iff a \out P)$.

\indentedlayout{

\proof

Consider any function $f:\P_1\cup\L_1\cup\Pl_1\to\P_2\cup\L_2\cup\Pl_2$.

\ind Suppose $f$ satisfies conditions~(a,b,c).

\iind Consider any separate points $a,b:\P_1$.

\iiind By theorem~1.16(i) choose a line $l:\L_1$ such that $a \in l$ and
$b \out l$.

\iiind Then $f(a) \in f(l)$ and $f(b) \out f(l)$,

\iiind so by axiom~1.1 $f(a) \apart f(b)$.

\iind This shows that $\forall a,b:\P_1\ (a \apart b \imp f(a) \apart f(b))$.

\iind Consider any separate lines $l,m:\L_1$.

\iiind By theorem~1.1(i) choose a point $a:\P_1$ such that $a \in l$ and $a
\out m$.

\iiind Then $f(a) \in f(l)$ and $f(a) \out f(m)$,

\iiind so by theorem~1.1(i) $f(l) \apart f(m)$.

\iind This shows that $\forall l,m:\L_1\ (l \apart m \imp f(l) \apart f(m))$.

\iind Consider any separate planes $P,Q:\Pl_1$.

\iiind By theorem~1.1(iii) choose a point $a:\P_1$ such that $a \in P$ and
$a \out Q$.

\iiind Then $f(a) \in f(P)$ and $f(a) \out f(Q)$,

\iiind so by theorem~1.1(iii) $f(P) \apart f(Q)$.

\iind This shows that $\forall P,Q:\Pl_1\ (P \apart Q \imp f(P) \apart
f(Q))$.

\iind Thus $f$ is positively injective.

\iind Consider any points $a,b:\P_1$ such that $f(a) \apart f(b)$.

\iiind By theorem~1.10(v) choose separate lines $l,m:\L_1$ such that $b \in
l,m$.

\iiind Then $f(b) \in f(l),f(m)$,

\iiind and, by the above, $f(l) \apart f(m)$,

\iiind so by theorem~1.2(ii) $f(a) \out f(l);f(m)$,

\iiind so $a \out l;m$,

\iiind so by axiom~1.1 $a \apart b$.

\iind This shows that $\forall a,b:\P_1\ (f(a) \apart f(b) \imp a \apart
b)$.

\iind Consider any lines $l,m:\L_1$ such that $f(l) \apart f(m)$.

\iiind By axiom~1.4 choose separate points $a,b\in l$.

\iiind Then $f(a),f(b) \in f(l)$ and $f(a) \apart f(b)$,

\iiind so by axiom~1.3 $f(a);f(b) \out f(m)$,

\iiind so $a;b \out m$,

\iiind so by axiom~1.1 $l \apart m$.

\iind This shows that $\forall l,m:\L_1\ (f(l) \apart f(m) \imp l \apart
m)$.

\iind Consider any planes $P,Q:\Pl_1$ such that $f(P) \apart f(Q)$.

\iiind By axiom~1.7 choose contralinear points $a,b,c\in P$.

\iiind Then $a \apart b$, so choose the line $l \equiv ab$.

\iiind Thus $c \out l$,

\iiind so $f(a) \apart f(b)$ and $f(a),f(b) \in f(l)$ and $f(c) \out f(l) =
f(a)f(b)$,

\iiind so $f(a),f(b),f(c)$ are contralinear;

\iiind moreover $f(a),f(b),f(c) \in f(P)$,

\iiind so by axiom~1.6 $f(a);f(b);f(c) \out f(Q)$,

\iiind so $a;b;c \out Q$,

\iiind so by axiom~1.1 $P \apart Q$.

\iind This shows that $\forall P,Q:\Pl_1\ (f(P) \apart f(Q) \imp P \apart
Q)$.

\iind Thus $f$ respects apartness, and so with the other conditions $f$ is an
i-homomorphism.

\iind We have already shown $f$ is positively injective, so it is an
i-monomorphism.

\ind This shows that if $f$ satisfies conditions~(a,b,c) then it is an
i-monomorphism.

\ind Conversely suppose $f:\G_1\to\G_2$ is an i-monomorphism.

\iind Consider any point $a:\P_1$ and any line $l:\L_1$ such that $a
\out l$.

\iiind By axiom~1.4 choose a point $b\in l$.

\iiind By axiom~1.1 $a \apart b$, so choose the line $m \equiv ab$.

\iiind Then $l \apart m$.

\iiind Since $f$ is positively injective $f(a) \apart f(b)$ and $f(l) \apart
f(m)$.

\iiind Since $f$ is an i-homomorphism $f(b) \in f(l)$ and $f(a),f(b) \in f(m)$,

\iiind so by theorem~1.2(ii) $f(a) \out f(l)$.

\iind This shows that $\forall a:\P_1\ \forall l:\L_1\ (a \out l \imp
f(a) \out f(l))$.

\iind Consider any point $a:\P_1$ and any plane $P:\Pl_1$ such that $a
\out P$.

\iiind By axiom~1.7 choose separate points $b,c\from P$.

\iiind Then $bc \liesin P$, so $a \out bc$,

\iiind so choose the plane $Q \equiv abc$.

\iiind By axiom~1.1 $P \apart Q$.

\iiind Since $f$ is positively injective $f(b) \apart f(c)$ and $f(P) \apart
f(Q)$.

\iiind Since $f$ is an i-homomorphism, $f(b),f(c) \in f(bc),f(P)$ and
$f(a),f(b),f(c) \in f(Q)$,

\iiind so $f(bc) \liesin f(P),f(Q)$,

\iiind so $f(P) \meets_{f(bc)} f(Q)$.

\iiind Also, by the above, $f(a) \out f(bc)$,

\iiind so, since $f(a) \in f(Q)$, this gives $f(a) \out f(P)$.

\iind This shows that $\forall a:\P_1\ \forall P:\Pl_1\ (a \out P \imp
f(a) \out f(P))$.

\iind Thus $f$ satisfies the conditions~(a,b,c)

\ind This shows that if $f$ is an i-monomorphism then it satisfies
conditions~(a,b,c).

This proves the theorem. \qed }

\theorem 7.2. For any function
$f:\P_1\cup\L_1\cup\Pl_1\to\P_2\cup\L_2\cup\Pl_2$ the following conditions are
equivalent.

\smallskip

\item{(a)} $f:\G_1\to\G_2$ is an i-isomorphism;

\smallskip

\item{(b)} $f$ satisfies the conditions

\itemitem{($\alpha$)} $f(\P_1)=\P_2 \and f(\L_1)=\L_2 \and f(\Pl_1)=\Pl_2$,

\itemitem{($\beta$)} $\forall a:\P_1\ \forall l:\L_1\ (f(a) \out f(l) \iff a
\out l)$,

\itemitem{($\gamma$)} $\forall a:\P_1\ \forall P:\Pl_1\ (f(a) \out f(P) \iff a
\out P)$;

\smallskip

\item{(c)} $f:\G_1\to\G_2$ is an i-homomorphism with an inverse
function $f\inv:\P_2\cup\L_2\cup\Pl_2\to\P_1\cup\L_1\cup\Pl_1$ that is an
i-homomorphism $f\inv:\G_2\to\G_1$.

\indentedlayout{

\proof

Consider any function $f:\P_1\cup\L_1\cup\Pl_1\to\P_2\cup\L_2\cup\Pl_2$.

\ind \under{(a)$\imp$(b)}

\ind Suppose $f$ is an i-isomorphism.

\iind Since $f(\P_1) \subseteq \P_2$ and $f(\L_1) \subseteq \L_2$ and $f(\Pl_1)
\subseteq \Pl_2$ and $f$ is surjective, condition~($\alpha$) follows.

\iind $f$ is also an i-monomorphism, so by theorem~7.1 the
conditions~($\beta,\gamma$) follow.

\ind This shows that if $f$ is an i-isomorphism then it satisfies
conditions~($\alpha,\beta,\gamma$).

\medbreak

\ind \under{(b)$\imp$(a)}

\ind Suppose $f$ satisfies conditions~($\alpha,\beta,\gamma$).

\iind By condition~($\alpha$) $f$ is surjective.

\iind By theorem~7.1 $f$ is an i-monomorphism.

\iind So $f$ is an $i$-isomorphism.

\ind This shows that if $f$ satisfies conditions~($\alpha,\beta,\gamma$) then
it is an i-isomorphism.

\medbreak

\ind \under{(a)$\and$(b)$\imp$(c)}

\ind Suppose $f$ is an i-isomorphism and satisfies
conditions~($\alpha,\beta,\gamma$).

\iind Then $f$ is an i-homomorphism,

\iind and $f:\P_1\cup\L_1\cup\Pl_1\to\P_2\cup\L_2\cup\Pl_2$ is positively
bijective, so it has an inverse function
$f\inv:\P_2\cup\L_2\cup\Pl_2\to\P_1\cup\L_1\cup\Pl_1$.

\iind Consider any point $a:\P_2$.

\iiind Then $f\inv(a): \P_1\cup\L_1\cup\Pl_1$.

\iiind If $f\inv(a): \L_1$ then $a=f(f\inv(a)) \in \L_2$, which is not so.

\iiind If $f\inv(a): \Pl_1$ then $a=f(f\inv(a)) \in \Pl_2$, which is not so.

\iiind so $f\inv(a): \P_1$.

\iind This shows that $f\inv(\P_2)\subseteq \P_1$.

\iind Similarly $f\inv(\L_2)\subseteq \L_1$ and $f\inv(\Pl_2)\subseteq \Pl_1$.

\iind Consider any points $a,b:\P_2$ such that $f\inv(a) \apart f\inv(b)$.

\iiind Then since $f$ is positively bijective $a = f(f\inv(a)) \apart
f(f\inv(b)) = b$.

\iind This shows that $\forall a,b:\P_2\ (f\inv(a) \apart f\inv(b) \imp a
\apart b)$.

\iind Similarly $\forall l,m:\L_2\ (f\inv(l) \apart f\inv(m) \imp l
\apart m)$

\iind and $\forall P,Q:\Pl_2\ (f\inv(P) \apart f\inv(Q) \imp P \apart Q)$.

\iind Thus $f\inv$ respects apartness.

\iind Consider any point $a:\P_2$ and any line $l:\L_2$ such that $f\inv(a)
\out f\inv(l)$.

\iiind Then, by condition~($\beta$), $a = f(f\inv(a)) \out f(f\inv(l)) =
l$.

\iind This shows that $\forall a:\P_2\ \forall l:\L_2\ (f\inv(a)
\out f\inv(l) \imp a \out l)$.

\iind Similarly $\forall a:\P_2\ \forall P:\Pl_2\ (f\inv(a)
\out f\inv(P) \imp a \out P)$.

\iind Thus $f\inv$ is an i-homomorphism.

\ind This shows that (a)$\and$(b)$\imp$(c).

\medbreak

\ind \under{(c)$\imp$(a)}

\ind Suppose $f:\G_1\to\G_2$ is an i-homomorphism with an inverse function
$f\inv:\P_2\cup\L_2\cup\Pl_2\to\P_1\cup\L_1\cup\Pl_1$ that is an i-homomorphism
$f\inv:\G_2\to\G_1$.

\iind Consider any points $a,b:\P_1$.

\iiind Since $f$ respects apartness, $f(a) \apart f(b) \imp a \apart b$.

\iiind Also, $f(a),f(b):\P_2$,

\iiind so, since $f\inv$ respects apartness, $a \apart b \imp f\inv(f(a))
\apart f\inv(f(b)) \imp f(a) \apart f(b)$.

\iind This shows that $\forall a,b:\P_1\ (a \apart b \iff f(a) \apart f(b))$.

\iind Similarly $\forall l,m:\L_1\ (l \apart m \iff f(l) \apart f(m))$
and $\forall P,Q:\Pl_1\ (P \apart Q \iff f(P) \apart f(Q))$.

\iind $f$ is also surjective since it has an inverse function.

\iind Thus $f$ is positively bijective,

\iind so it is an i-isomorphism.

\ind This shows that if $f$ is an i-homomorphism with an inverse function that
is also an i-homomorphism then it is an i-isomorphism.

This shows that, for any $f$, the conditions~(a,b,c) are equivalent. \qed }

\medbreak\f
Now consider incidence-order geometries $\G_1 \equiv \iogeom{_1}$ and $\G_2
\equiv \iogeom{_2}$.

\defn A \i{homomorphism} $f:\G_1\to\G_2$, where $\G_1 \equiv \iogeom{_1}$ and
$\G_2 \equiv \iogeom{_2}$ are incidence-order geometries, is a homomorphism of
incidence geometries $f:\igeom{_1}\to\igeom{_2}$ such that

\blob $\forall l:\L_1\ \forall a,b,c\fromsub_1 l\ (\B_2(f(a),f(b),f(c))
\imp \B_1(a,b,c))$,

\blob $\forall a,b,c:\P_1\ (\B_1(a,b,c) \and f(a) \apart_2 f(b) \imp f(a)
\apart_2 f(c))$.

\defn A \i{monomorphism} of incidence-order geometries is a positively
injective homomorphism.

\defn An \i{isomorphism} of incidence-order geometries is a positively
bijective homomorphism.

\medbreak\f
I shall sometimes abbreviate \ic{homomorphism of incidence-order geometries} to
\ic{io-homo\-morph\-ism}, \ic{monomorphism of incidence-order geometries} to
\ic{io-mono\-morph\-ism}, and \ic{isomorphism of incidence-order geometries} to
\ic{io-isomorphism}.

\theorem 7.3. A function $f:\P_1\cup\L_1\cup\Pl_1\to\P_2\cup\L_2\cup\Pl_2$ is
an io-monomorphism $f:\G_1\to\G_2$ iff it is an i-monomorphism such that

\item{(a)} $\forall a,b,c:\P_1\ (\B(a,b,c) \iff \B(f(a),f(b),f(c)))$.

\indentedlayout{

\proof

Consider any function $f:\P_1\cup\L_1\cup\Pl_1\to\P_2\cup\L_2\cup\Pl_2$.

\ind Suppose $f$ is an i-monomorphism and satisfies condition~(a).

\iind Then $f$ is a positively injective i-homomorphism.

\iind Also, the conditions for an io-homomorphism hold.

\iind Hence $f$ is an io-monomorphism.

\ind This shows that if $f$ is an i-monomorphism satisfying condition~(a)
then it is an io-mono\-morphism.

\ind Conversely suppose $f$ is an io-monomorphism.

\iind Then $f$ is an io-homomorphism and so an i-homomorphism.

\iind $f$ is also positively injective, so it is an i-monomorphism.

\iind Consider any points $a,b,c:\P_1$.

\iiind Suppose $\B(f(a),f(b),f(c))$.

\iiiind Then $f(b) \apart f(c)$,

\iiiind so, since $f$ respects apartness, $b \apart c$.

\iiiind Then $b,c \in bc$, so $f(b),f(c) \in f(bc)$, so $f(a) \in f(bc)$ too,

\iiiind so by theorem~7.1 $a \in bc$,

\iiiind so, since $f$ is an io-homomorphism, $\B(a,b,c)$.

\iiind This shows that $\B(f(a),f(b),f(c)) \imp \B(a,b,c)$.

\iiind Conversely suppose $\B(a,b,c)$.

\iiiind Then $\apart\!(a,b,c)$ and $a,b,c \in bc$,

\iiiind so, since $f$ is positively injective, $\apart\!(f(a),f(b),f(c))$,

\iiiind and also $f(a),f(b),f(c) \in f(bc)$,

\iiiind so $\B(f(a),f(b),f(c)) \OR \B(f(a),f(c),f(b)) \OR
\B(f(c),f(a),f(b))$.

\iiiind If $\B(f(a),f(c),f(b))$ then $\B(a,c,b)$, which is not so.

\iiiind If $\B(f(c),f(a),f(b))$ then $\B(c,a,b)$, which is not so.

\iiiind Thus $\B(f(a),f(b),f(c))$.

\iiind This shows that $\B(a,b,c) \imp \B(f(a),f(b),f(c))$.

\iind This shows that $\forall a,b,c:\P_1\ (\B(a,b,c) \iff
\B(f(a),f(b),f(c)))$, which is condition~(a).

\ind This shows that if $f$ is an io-monomorphism then it is an
i-mono\-morphism satisfying condition~(a).

This proves the theorem. \qed }

\theorem 7.4. For any function
$f:\P_1\cup\L_1\cup\Pl_1\to\P_2\cup\L_2\cup\Pl_2$ the following conditions are
equivalent.

\item{(a)} $f:\G_1\to\G_2$ is an io-isomorphism;

\item{(b)} $f:\G_1\to\G_2$ is an i-isomorphism with $\forall a,b,c:\P_1\
(\B(a,b,c) \iff \B(f(a),f(b),f(c)))$;

\item{(c)} $f:\G_1\to\G_2$ is an io-homomorphism with an inverse function
$f\inv:\P_2\cup\L_2\cup\Pl_2\to\P_1\cup\L_1\cup\Pl_1$ that is an io-homomorphism
$f\inv:\G_2\to\G_1$.

\indentedlayout{

\proof

Consider any function $f:\P_1\cup\L_1\cup\Pl_1\to\P_2\cup\L_2\cup\Pl_2$.

\ind \under{(a)$\iff$(b)}

\ind $f$ is an io-isomorphism iff it is a surjective io-monomorphism

\ind iff (by theorem~7.3) it is a surjective i-monomorphism such that
$\forall a,b,c:\P_1\ (\B(a,b,c) \iff \B(f(a),f(b),f(c)))$

\ind iff it is an i-isomorphism such that
$\forall a,b,c:\P_1\ (\B(a,b,c) \iff \B(f(a),f(b),f(c)))$.

\medbreak

\ind \under{(a)$\and$(b)$\imp$(c)}

\ind Suppose $f$ is an io-isomorphism and an i-isomorphism such that
$\forall a,b,c:\P_1\ (\B(a,b,c) \iff \B(f(a),f(b),f(c)))$.

\iind Then $f$ is an io-homomorphism.

\iind By theorem~7.2 $f$ has an inverse $f\inv$ that is an i-homomorphism.

\iind So $\forall l:\L_2\ \forall a,b,c\in l\
(\B(f\inv(a),f\inv(b),f\inv(c)) \imp \B(a,b,c))$

\iind and $\forall a,b,c:\P_2\ (\B(a,b,c) \and f\inv(a) \apart f\inv(b) \imp
f\inv(a) \apart f\inv(c))$,

\iind so $f\inv$ is an io-homomorphism.

\ind This shows that (a)$\and$(b)$\imp$(c).

\medbreak

\ind \under{(c)$\imp$(a)}

\ind Suppose $f$ is an io-homomorphism with an inverse that is also an
io-homomorphism.

\iind Then $f$ and $f\inv$ are i-homomorphisms,

\iind so by theorem~7.2 $f$ is an i-isomorphism and so is positively bijective,

\iind so $f$ is an io-isomorphism.

\ind This shows that if $f$ is an io-homomorphism with an inverse that is also
an \newline io-homomorphism then $f$ is an io-isomorphism.

This shows that, for any $f$, the conditions~(a,b,c) are equivalent. \qed }

\medbreak\f
Now consider incidence-order-congruence geometries $\G_1 \equiv \iocgeom{_1}$
and $\G_2 \equiv \iocgeom{_2}$.

\defn A \i{homomorphism} $f:\G_1\to\G_2$, where $\G_1=\iocgeom{_1}$ and
$\G_2=\iocgeom{_2}$ are incidence-order-congruence geometries, is a homomorphism
of incidence-order geometries $f:\iogeom{_1}\to\iogeom{_2}$ such that

\blob $\forall a,b,c,d:\P_1\ (\seg{f(a)}{f(b)} \shorter_2 \seg{f(c)}{f(d)}
\imp \seg ab \shorter_1 \seg cd)$.

\defn A \i{monomorphism} of incidence-order-congruence geometries is a
positively injective homomorphism.

\defn An \i{isomorphism} of incidence-order-congruence geometries is a
positively bijective homomorphism.

\medskip\f
We write $\G_1 \iso \G_2$ iff there exists an isomorphism $f:\G_1 \to \G_2$. I
shall sometimes abbreviate \ic{homomorphism of incidence-order-congruence
geometries} to \ic{ioc-homomorphism}, \ic{monomorphism of
incidence-order-congruence geometries} to \ic{ioc-mono\-morph\-ism}, and
\ic{isomorphism of incidence-order-congruence geometries} to
\ic{ioc-isomorphism}.

\theorem 7.5. A function $f:\P_1\cup\L_1\cup\Pl_1\to\P_2\cup\L_2\cup\Pl_2$ is
an ioc-monomorphism $f:\G_1\to\G_2$ iff it is an io-monomorphism such that

\item{(a)} $\forall a,b,c,d:\P_1\ (\seg{f(a)}{f(b)} \shorter_2 \seg{f(c)}{f(d)}
\iff \seg ab \shorter_1 \seg cd)$.

\indentedlayout{

\proof

Consider any function $f:\P_1\cup\L_1\cup\Pl_1\to\P_2\cup\L_2\cup\Pl_2$.

\ind Suppose $f$ is an io-monomorphism satisfying condition~(a).

\iind Then $f$ is an io-homomorphism,

\iind and hence by condition~(a) it is an ioc-homomorphism.

\iind It is also positively injective,

\iind so $f$ is an ioc-monomorphism.

\ind This shows that if $f$ is an io-monomorphism satisfying condition~(a) then
it is an ioc-monomorphism.

\ind Conversely suppose $f$ is an ioc-monomorphism.

\iind Then $f$ is an ioc-homomorphism, and so an io-homomorphism,

\iind but it is also positively injective, so it is an io-monomorphism.

\iind Consider any points $a,b,c,d:\P_1$.

\iiind Since $f$ is an ioc-homomorphism, $\seg{f(a)}{f(b)} \shorter
\seg{f(c)}{f(d)} \imp \seg ab \shorter \seg cd$.

\iiind Conversely suppose $\seg ab \shorter \seg cd$.

\iiiind By theorem~4.4(i) (positive line segments) $c \apart d$,

\iiiind so, since $f$ is positively injective, $f(c) \apart f(d)$,

\iiiind so by theorem~4.4(v) $f(a) \apart f(b) \OR \seg{f(a)}{f(b)} \shorter
\seg{f(c)}{f(d)}$.

\iiiind Suppose $f(a) \apart f(b)$.

\iiiiind Then since $f$ respects apartness $a \apart b$,

\iiiiind so by axiom~4.2 choose a point $b'$ such that $\B(d,c,b')$ and $\seg
ab \cong \seg c{b'}$

\iiiiind and choose a point $b''$ such that $\B(b',c,b'')$ and $\seg ab
\cong \seg c{b''}$.

\iiiiind Then $\seg{f(a)}{f(b)} \cong \seg{f(c)}{f(b')},\,
\seg{f(c)}{f(b'')}$.

\iiiiind Also $\seg c{b'}, \seg c{b''} \cong \seg ab \shorter \seg cd$,

\iiiiind so by theorem~4.2(ii) $b',b'' \apart d$,

\iiiiind so in fact $\apart\!(b',b'',d)$,

\iiiiind so, since $f$ is positively injective,
$\apart\!(f(b'),f(b''),f(d))$.

\iiiiind Also $b'',d \in b'c$, so $d \in b'b''$, so $f(d) \in f(b'b'') =
f(b')f(b'')$.

\iiiiind Thus by axiom~4.3 $\seg{f(c)}{f(d)} \incong
\seg{f(c)}{f(b')};\seg{f(c)}{f(b'')}$,

\iiiiind i.e., $\seg{f(c)}{f(d)} \incong \seg{f(a)}{f(b)}$,

\iiiiind i.e., $\seg{f(c)}{f(d)} \shorter \seg{f(a)}{f(b)} \OR
\seg{f(a)}{f(b)} \shorter \seg{f(c)}{f(d)}$.

\iiiiind If $\seg{f(c)}{f(d)} \shorter \seg{f(a)}{f(b)}$ then
$\seg cd \shorter \seg ab$, which is not so.

\iiiiind So $\seg{f(a)}{f(b)} \shorter \seg{f(c)}{f(d)}$.

\iiiind This shows that $f(a) \apart f(b) \imp \seg{f(a)}{f(b)} \shorter
\seg{f(c)}{f(d)}$.

\iiiind Thus in either case $\seg{f(a)}{f(b)} \shorter \seg{f(c)}{f(d)}$.

\iiind This shows that $\seg ab \shorter \seg cd \imp
\seg{f(a)}{f(b)} \shorter \seg{f(c)}{f(d)}$.

\iind This shows that $\forall a,b,c,d:\P_1\ (\seg ab \shorter \seg cd \iff
\seg{f(a)}{f(b)} \shorter \seg{f(c)}{f(d)})$, which is condition~(a).

\ind This shows that if $f$ is an ioc-monomorphism then it is an
io-monomorphism satisfying condition~(a).

This proves the theorem. \qed }

\theorem 7.6. For any function
$f:\P_1\cup\L_1\cup\Pl_1\to\P_2\cup\L_2\cup\Pl_2$ the following conditions are
equivalent.

\item{(a)} $f:\G_1\to\G_2$ is an ioc-isomorphism;

\item{(b)} $f$ is an io-isomorphism such that
$\forall a,b,c,d:\P_1\ (\seg{f(a)}{f(b)} \shorter_2 \seg{f(c)}{f(d)} \iff \seg
ab \shorter_1 \seg cd)$.

\item{(c)} $f:\G_1\to\G_2$ is a ioc-homomorphism with an inverse function
$f\inv:\P_2\cup\L_2\cup\Pl_2\to\P_1\cup\L_1\cup\Pl_1$ that is an
ioc-homomorphism $f\inv:\G_2\to\G_1$.

\indentedlayout{

\proof

Consider any function $f:\P_1\cup\L_1\cup\Pl_1\to\P_2\cup\L_2\cup\Pl_2$.

\ind \under{(a)$\iff$(b)}

\ind $f:\G_1\to\G_2$ is an ioc-isomorphism

\ind iff it is a surjective ioc-monomorphism

\ind iff (by theorem~7.5) it is a surjective io-monomorphism such that $\forall
a,b,c,d:\P_1\ (\seg{f(a)}{f(b)} \shorter \seg{f(c)}{f(d)} \iff \seg ab \shorter
\seg cd)$

\ind iff it is an io-isomorphism such that $\forall
a,b,c,d:\P_1\ (\seg{f(a)}{f(b)} \shorter \seg{f(c)}{f(d)} \iff \seg ab \shorter
\seg cd)$.

\medbreak

\ind \under{(a)$\and$(b)$\imp$(c)}

\ind Suppose $f$ is an ioc-isomorphism and an io-isomorphism such that $\forall
a,b,c,d:\P_1\ (\seg{f(a)}{f(b)} \shorter \seg{f(c)}{f(d)} \iff \seg ab \shorter
\seg cd)$.

\iind Then $f$ is an ioc-homomorphism.

\iind By theorem~7.4 $f$ has an inverse $f\inv$ that is an io-homomorphism.

\iind So $\forall a,b,c,d:\P_2\ (\seg{f\inv(a)}{f\inv(b)} \shorter
\seg{f\inv(c)}{f\inv(d)} \imp \seg ab \shorter \seg cd)$,

\iind so $f\inv$ is an ioc-homomorphism.

\ind This shows that (a)$\and$(b)$\imp$(c).

\medbreak

\ind \under{(c)$\imp$(a)}

\ind Suppose $f$ is an ioc-homomorphism with an inverse that is also an
ioc-homomorphism.

\iind Then $f$ and $f\inv$ are io-homomorphisms,

\iind so by theorem~7.4 $f$ is an io-isomorphism and so is positively
bijective,

\iind so $f$ is an ioc-isomorphism.

\ind This shows that if $f$ is an ioc-homomorphism with an inverse
that is also an \newline ioc-homomorphism then $f$ is an ioc-isomorphism.

This shows that, for any $f$, the conditions~(a,b,c) are equivalent. \qed }

\subhead{7.2. Properties preserved by homomorphisms and monomorphisms}

\theorem 7.7. If $f:\igeom{_1}\to\igeom{_2}$ is a homomorphism of
incidence geometries then

\item{(i)} $\forall a,b:\P_1\ (f(a) \apart f(b) \imp f(ab) = f(a)f(b))$,

\item{(ii)} $\forall a,b,c:\P_1\ (f(a),f(b),f(c) \cl \imp a,b,c \cl \and
\newline f(abc) = f(a)f(b)f(c))$,

\item{(iii)} $\forall a,b,c,d:\P_1\ (f(a),f(b),f(c),f(d) \cp \imp a,b,c,d
\cp)$.

\medskip\f
Moreover if $f$ is a monomorphism then

\item{(iv)} $\forall a,b,c:\P_1\ (a,b,c \cl \iff f(a),f(b),f(c) \cl)$

\item{(v)} $\forall a,b,c,d:\P_1\ (a,b,c,d \cp \iff f(a),f(b),f(c),f(d) \cp)$.

\indentedlayout{

\proof

(i)

Consider any points $a,b:\P_1$ such that $f(a) \apart f(b)$.

\ind Then $a \apart b$,

\ind so $a,b \in ab$,

\ind so $f(a),f(b) \in f(ab)$.

\ind But on the other hand $f(a),f(b) \in f(a)f(b)$.

\ind So $f(ab) = f(a)f(b)$.

This shows that $\forall a,b:\P_1\ (f(a) \apart f(b) \imp f(ab) = f(a)f(b))$.

\medbreak

(ii)

Consider any points $a,b,c:\P_1$ such that $f(a),f(b),f(c)$ are contralinear.

\ind Then $f(b) \apart f(c)$,

\ind so $b \apart c$.

\ind Using part~(i), $f(a) \out f(b)f(c) = f(bc)$,

\ind so $a \out bc$,

\ind so $a,b,c$ are contralinear.

\ind Since $a,b,c \in abc$, we have $f(a),f(b),f(c) \in f(abc)$.

\ind On the other hand $f(a),f(b),f(c) \in f(a)f(b)f(c)$.

\ind So $f(abc) = f(a)f(b)f(c)$.

This shows that $\forall a,b,c:\P_1\ (f(a),f(b),f(c) \cl \imp a,b,c \cl \and
f(abc) = f(a)f(b)f(c))$.

\medbreak

(iii)

Consider any points $a,b,c,d:\P_1$ such that $f(a),f(b),f(c),f(d)$ are
contraplanar.

\ind Then $f(b),f(c),f(d)$ are contralinear and $f(a) \out f(b)f(c)f(d)$,

\ind so by part~(ii) $b,c,d$ are contralinear and $f(a) \out f(b)f(c)f(d)
= f(bcd)$,

\ind so $a \out bcd$,

\ind so $a,b,c,d$ are contraplanar.

This shows that $\forall a,b,c,d:\P_1\ (f(a),f(b),f(c),f(d) \cp \imp a,b,c,d
\cp)$.

\medbreak

Assume from now on that $f$ is a monomorphism.

(iv)

Consider any contralinear points $a,b,c:\P_1$.

\ind Then $b \apart c$ and $a \out bc$,

\ind so $f(b) \apart f(c)$ and $f(a) \out f(bc)$,

\ind so by part~(i) $f(bc) = f(b)f(c)$,

\ind so $f(a) \out f(b)f(c)$,

\ind so $f(a),f(b),f(c)$ are contralinear.

This shows that $\forall a,b,c:\P_1\ (a,b,c \cl \imp f(a),f(b),f(c) \cl)$.

The converse was shown in part~(ii).

\medbreak

(v)

Consider any contraplanar points $a,b,c,d:\P_1$.

\ind Then $b,c,d$ are contralinear and $a \out bcd$,

\ind so by part~(iv) $f(b),f(c),f(d)$ are contralinear,

\ind and $f(a) \out f(bcd)$.

\ind By part~(ii) $f(bcd) = f(b)f(c)f(d)$,

\ind so $f(a) \out f(b)f(c)f(d)$.

\ind Thus $f(a),f(b),f(c),f(d)$ are contraplanar.

This shows that $\forall a,b,c,d:\P_1\ (a,b,c,d \cp \imp 
f(a),f(b),f(c),f(d) \newline \cp)$.

The converse was shown in part~(iii). \qed }

\theorem 7.8. If $f:\igeom{_1}\to\igeom{_2}$ is a monomorphism of
incidence geometries then

\item{(i)} $\forall P:\Pl_1\ \forall l:\L_1\ (l \liesin P \iff f(l)
\liesin f(P))$

\item{(ii)} $\forall P:\Pl_1\ \forall l:\L_1\ (l \liesout P \iff f(l)
\liesout f(P))$

\item{(iii)} $\forall P:\Pl_1\ \forall l:\L_1\ (P \meets l \imp f(P) \meets
f(l))$

\medskip\f
(Note that we do not have the converse of (iii).)

\indentedlayout{

\proof

(i)

Consider any plane $P:\Pl_1$ and any line $l:\L_1$.

\ind Suppose $l \liesin P$.

\iind Choose separate points $a,b:\P_1$ such that $a,b\in l,P$.

\iind Then $f(a) \apart f(b)$ and $f(a),f(b) \in f(l),f(P)$,

\iind so $f(l) \liesin f(P)$.

\ind This shows that $l \liesin P \imp f(l) \liesin f(P)$.

\ind Conversely suppose $f(l) \liesin f(P)$.

\iind Consider any point $a \from l$.

\iiind Then $f(a) \in f(l)$,

\iiind so $f(a) \in f(P)$,

\iiind so $a \in P$.

\iind This shows that $\forall a\from l\ a\in P$,

\iind so $l \liesin P$.

\ind This shows that $f(l) \liesin f(P) \imp l \liesin P$.

This shows that $\forall P:\Pl_1\ \forall l:\L_1\ (l \liesin P \iff f(l) \liesin
f(P))$

(ii)

Consider any plane $P:\Pl_1$ and any line $l:\L_1$.

\ind Suppose $l \liesout P$.

\iind Choose a point $a \from l$ such that $a \out P$.

\iind Then $f(a) \in f(l)$ and $f(a) \out f(P)$,

\iind so $f(l) \liesout f(P)$.

\ind This shows that $l \liesout P \imp f(l) \liesout f(P)$.

\ind Conversely suppose $f(l) \liesout f(P)$.

\iind Consider any separate points $a,b \from l$.

\iiind Then $f(a),f(b) \from f(l)$ and $f(a) \apart f(b)$,

\iiind so $f(a);f(b) \out f(P)$,

\iiind so $a;b \out P$.

\iind This shows that $\forall^\# a,b \from l\ a;b \out P$,

\iind so $l \liesout P$.

\ind This shows that $f(l) \liesout f(P) \imp l \liesout P$.

This shows that $\forall P:\Pl_1\ \forall l:\L_1\ (l \liesout P \iff f(l)
\liesout f(P))$.

\medbreak

(iii)

Consider any plane $P:\Pl_1$ and any line $l:\L_1$.

\ind Suppose $P \meets l$.

\iind Choose the point $a:\P_1$ such that $P \meets_a l$.

\iind Then $a \in P,l$ and $l \liesout P$,

\iind so $f(a) \in f(P),f(l)$,

\iind and by part~(ii) $f(l) \liesout f(P)$.

\iind So $f(P) \meets f(l)$.

\ind This shows that $P \meets l \imp f(P) \meets f(l)$.

This shows that $\forall P:\Pl_1\ \forall l:\L_1\ (P \meets l \imp f(P) \meets
f(l))$. \qed }

\theorem 7.9. If $f,g:\igeom{_1}\to\igeom{_2}$ are monomorphisms of
incidence geometries with $f|_{\P_1}=g|_{\P_1}$, then $f=g$.

\indentedlayout{

\proof

Consider any i-monomorphisms $f,g:\igeom{_1}\to\igeom{_2}$ such that
$f|_{\P_1}=g|_{\P_1}$.

\ind Consider any line $l:\L_1$.

\iind Choose separate points $a,b\from l$.

\iind Then by theorem~7.1 $f(a) \apart f(b)$,

\iind and $f(a),f(b) \in f(l),g(l)$,

\iind so by theorem~1.2(i) $f(l) = g(l)$.

\ind This shows that $\forall l:\L_1\ f(l) = g(l)$.

\ind Consider any plane $P:\Pl_1$.

\iind Choose contralinear points $a,b,c\from P$.

\iind Then by theorem~7.7(iv) $f(a),f(b),f(c)$ are contralinear,

\iind and $f(a),f(b),f(c) \in f(P),g(P)$,

\iind so by theorem~1.7(i) $f(P) = g(P)$.

\ind This shows that $\forall P:\Pl_1\ f(P) = g(P)$.

\ind Thus $f = g$.

This proves the theorem. \qed }

\theorem 7.10. For any incidence geometries $\G_1,\G_2$, any function
$f:\P_1\to\P_2$ such that

\smallskip

\item{(a)} $\forall a,b,c,d:\P_1\ (a,b,c,d \cp \iff f(a),f(b),f(c),f(d) \cp)$,

\item{(b)} $f$ is surjective

\smallskip\f
can be extended uniquely to an i-isomorphism $f:\G_1\to\G_2$.

\indentedlayout{

\proof

Consider any function $f:\P_1\to\P_2$ satisfying conditions~(a,b).

\ind Consider any points $a,b,c:\P_1$.

\iind Suppose $a,b,c$ are contralinear.

\iiind By theorem~1.4(iv) choose a point $d \out abc$.

\iiind Then $a,b,c,d$ are contraplanar,

\iiind so by condition~(a) $f(a),f(b),f(c),f(d)$ are contraplanar,

\iiind so $f(a),f(b),f(c)$ are contralinear.

\iind This shows that $a,b,c \cl \imp f(a),f(b),f(c) \cl$.

\iind Conversely suppose $f(a),f(b),f(c)$ are contralinear.

\iiind By theorem~1.4(iv) choose a point $d' \out f(a)f(b)f(c)$.

\iiind Since $f$ is surjective choose a point $d:\P_1$ such that $f(d) = d'$.

\iiind Then $f(a),f(b),f(c),f(d)$ are contraplanar,

\iiind so by condition~(a) $a,b,c,d$ are contraplanar,

\iiind so $a,b,c$ are contralinear.

\iind This shows that $f(a),f(b),f(c) \cl \imp a,b,c \cl$.

\ind This shows that $\forall a,b,c:\P_1\ (a,b,c \cl \iff f(a),f(b),f(c) 
\newline \cl)$.~(1)

\ind Consider any points $a,b:\P_1$.

\iind Suppose $a \apart b$.

\iiind By theorem~1.4(iii) choose a point $c \out ab$.

\iiind Then $a,b,c$ are contralinear,

\iiind so by (1) $f(a),f(b),f(c)$ are contralinear,

\iiind so $f(a) \apart f(b)$.

\iind This shows that $a \apart b \imp f(a) \apart f(b)$.

\iind Conversely suppose $f(a) \apart f(b)$.

\iiind By theorem~1.4(iii) choose a point $c' \out f(a)f(b)$.

\iiind Since $f$ is surjective choose a point $c:\P_1$ such that $f(c) = c'$.

\iiind Then $f(a),f(b),f(c)$ are contralinear,

\iiind so by (1) $a,b,c$ are contralinear,

\iiind so $a \apart b$.

\iind This shows that $f(a) \apart f(b) \imp a \apart b$.

\ind This shows that $\forall a,b:\P_1\ (a \apart b \iff f(a) \apart
f(b))$.~(2)

\ind Consider any points $a,b,a',b':\P_1$ such that $a \apart b$ and $a' \apart
b'$.

\iind Then by (2) $f(a) \apart f(b)$ and $f(a') \apart f(b')$,

\iind so
$$\kern-24pt\eqqalign\ {
ab \apart a'b' &\iff a;b \out a'b' &\hskip-54pt\text{by theorem~1.3(i)} \cr
&\iff a,a',b' \cl \OR b,a',b' \cl &\cr
&\iff f(a),f(a'),f(b') \cl \OR f(b),f(a'),f(b') \cl &\text{by (1)} \cr
&\iff f(a) \out f(a')f(b') \OR f(b) \out f(a')f(b') &\cr
&\iff f(a)f(b) \apart f(a')f(b') &\hskip-54pt\text{by theorem~1.3(i).}\cr
}$$

\ind This shows that $\forall^\# a,b:\P_1\ \forall^\# a',b':\P_1\ (ab \apart
a'b' \iff f(a)f(b) \apart f(a')f(b'))$.~(3)

\ind Consider any contralinear points $a,b,c$ and any contralinear points
$a',b',c'$.

\iind Then by (1) $f(a),f(b),f(c)$ and $f(a'),f(b'),f(c')$ are contralinear,

\iind so
$$\eqqalign{\hskip-80pt}{
abc \apart a'b'c'\iff\,& a;b;c \out a'b'c' &\text{by theorem~1.8(i)} \cr
\iff\,& a,a',b',c' \text{ c.p.} \OR b,a',b',c' \text{ c.p.} \OR
c,a',b',c' \text{ c.p.} &\cr
\iff\,& f(a),f(a'),f(b'),f(c') \text{ c.p.} \OR
f(b),f(a'),f(b'),f(c') \text{ c.p.} \OR &\cr&
f(c),f(a'),f(b'),f(c') \text{ c.p.} &\text{by condition~(a)} \cr
\iff\,& f(a);f(b);f(c) \out f(a')f(b')f(c') &\cr
\iff\,& f(a)f(b)f(c) \apart f(a')f(b')f(c')
&\text{by theorem~1.8(i)}\cr
}$$
where \ic{c.p.} is short for \ic{contraplanar}.

\ind This shows that $\forall^\text{cl} a,b,c:\P_1\ \forall^\text{cl}
a',b',c':\P_1\ (abc \apart a'b'c' \iff f(a)f(b)f(c) \apart
f(a')f(b')f(c'))$.~(4)

\ind Thanks to (3) and (4) we can extend $f$ to $\L_1$ and $\Pl_1$ by
$$\eqalign{
\forall^\# a,b:\P_1\ f(ab) &= f(a)f(b) \cr
\forall^\text{cl} a,b,c:\P_1\ f(abc) &= f(a)f(b)f(c).
}$$

\ind Thus $f(\L_1) \subseteq \L_2$ and $f(\Pl_1) \subseteq \Pl_2$.

\ind Consider any line $l':\L_2$.

\iind Choose separate points $a',b' \in l'$.

\iind By condition~(b) choose points $a,b:\P_1$ such that $f(a) = a'$ and
$f(b) = b'$.

\iind By (2) $a \apart b$,

\iind so $f(ab) = a'b' = l'$.

\iind Thus $\exists l:\L_1\ f(l) = l'$.

\ind This shows that $\forall l':\L_2\ \exists l:\L_1\ f(l) = l'$, i.e.,
$f(\L_1) = \L_2$.

\ind Consider any plane $P':\Pl_2$.

\iind Choose contralinear points $a',b',c' \in P'$.

\iind By condition~(b) choose points $a,b,c:\P_1$ such that $f(a) = a'$ and
$f(b) = b'$ and $f(c) = c'$.

\iind By (1) $a,b,c$ are contralinear,

\iind so $f(abc) = a'b'c' = P'$.

\iind Thus $\exists P:\Pl_1\ f(P) = P'$.

\ind This shows that $\forall P':\Pl_2\ \exists P:\Pl_1\ f(P) = P'$, i.e.,
$f(\Pl_1) = \Pl_2$.

\ind Consider any point $a:\P_1$ and any line $l:\L_1$.

\iind Choose separate points $b,c \from l$.

\iind Then $f(b) \apart f(c)$ and $f(l) = f(b)f(c)$,

\iind so $a \out l \iff a,b,c \cl \iff f(a),f(b),f(c) \cl \iff f(a) \out f(l)$.

\ind This shows that $\forall a:\P_1\ \forall l:\L_1\ (f(a) \out f(l) \iff
a \out l)$.

\ind Consider any point $a:\P_1$ and any plane $P:\Pl_1$.

\iind Choose contralinear points $b,c,d \from P$.

\iind Then $f(b),f(c),f(d)$ are contralinear and $f(P) = f(b)f(c)f(d)$,

\iind so $a \out P \iff a,b,c,d \cp \iff f(a),f(b),f(c),f(d) \cp \iff
f(a) \out f(P)$.

\ind This shows that $\forall a:\P_1\ \forall P:\Pl_1\ (f(a) \out f(P) \iff
a \out P)$.

\ind This verifies the conditions in theorem~7.2(b), and so $f:\G_1\to\G_2$ is
an i-isomorphism.

\ind The uniqueness of the i-isomorphism follows from theorem~7.9.

This proves the theorem. \qed }

\theorem 7.11. If $f:\iogeom{_1}\to\iogeom{_2}$ is a homomorphism of
incidence-order geometries then

\item{(i)} $\forall a,b,c:\P_1\ (f(a),f(b) \apart f(c) \and \B(a,c,b) \imp
\B(f(a),f(c),f(b)))$

\item{(ii)} $\forall a,b,c:\P_1\ (f(a),f(b) \apart f(c) \and a \sim_c b \imp
f(a) \sim_{f(c)} f(b))$.

\item{(iii)} $\forall l:\L_1\ \forall a,b,c\from l\ (f(a) \sim_{f(c)} f(b) \imp
a \sim_c b)$

\item{(iv)} $\forall l:\L_1\ \forall a,b,c,d\from l\ (\T(f(a),f(b),f(c),f(d))
\imp \T(a,b,c,d))$.

\medskip\f
Moreover if $f$ is a monomorphism then

\item{(v)} $\forall a,b,c:\P_1\ (a \sim_c b \iff f(a) \sim_{f(c)} f(b))$,

\item{(vi)} $\forall a,b,c,d:\P_1\ (\T(a,b,c,d) \iff
\T(f(a),f(b),f(c),f(d)))$.

\indentedlayout{

\proof

(i)

Consider any points $a,b,c:\P_1$ such that $f(a),f(b) \apart f(c)$ and
$\B(a,c,b)$.

\ind Then $a,b,c \in ab$, so $f(a),f(b),f(c) \in f(ab)$.

\ind By the definition of an io-homomorphism, $f(a) \apart f(b)$.

\ind Thus $\apart\!(f(a),f(b),f(c))$,

\ind so by axiom~2.6 $\B(f(a),f(b),f(c)) \OR \B(f(a),f(c),f(b)) \OR
\B(f(c),f(a),f(b))$.

\ind If $\B(f(a),f(b),f(c))$ then by the definition of an io-homomorphism
$\B(a,b,c)$, which is not so.

\ind Similarly if $\B(f(c),f(a),f(b))$ then $\B(c,a,b)$, which is not so.

\ind Thus in fact $\B(f(a),f(c),f(b))$.

This shows that $\forall a,b,c:\P_1\ (f(a),f(b) \apart f(c) \and \B(a,c,b) \imp
\B(f(a),f(c),f(b)))$.

\medbreak

(ii)

Consider any points $a,b,c:\P_1$ such that $f(a),f(b) \apart f(c)$ and $a \sim_c
b$.

\ind Choose a point $d:\P_1$ such that $\B(a,c,d)$ and $\B(b,c,d)$.

\ind Defining a line $l \equiv cd$, we have $a,b,c \in l$,

\ind so $f(a),f(b),f(c) \in f(l)$,

\ind so $f(a) \sim_{f(c),f(l)} f(b) \OR f(a) \simapart_{f(c),f(l)} f(b)$.

\ind Suppose $f(a) \simapart_{f(c),f(l)} f(b)$.

\iind Then $\B(f(a),f(c),f(b))$,

\iind so $\B(a,c,b)$,

\iind which contradicts $a \sim_c b$.

\ind This rules out $f(a) \simapart_{f(c),f(l)} f(b)$,

\ind so in fact $f(a) \sim_{f(c),f(l)} f(b)$,

\ind so $f(a) \sim_{f(c)} f(b)$.

This shows that $\forall a,b,c:\P_1\ (f(a),f(b) \apart f(c) \and a \sim_c b \imp
f(a) \sim_{f(c)} f(b))$.

\medbreak

(iii)

Consider any line $l:\L_1$ and points $a,b,c\from l$ such that $f(a) \sim_{f(c)}
f(b)$.

\ind Then $f(a),f(b) \apart f(c)$,

\ind so $a,b \apart c$,

\ind so $a \sim_{cl} b \OR a \simapart_{cl} b$.

\ind If $a \simapart_{cl} b$, i.e., $\B(a,c,b)$, then by part~(i)
$\B(f(a),f(c),f(b))$, which is not true.

\ind So in fact $a \sim_{cl} b$, i.e., $a \sim_c b$.

This shows that $\forall l:\L_1\ \forall a,b,c\from l\ (f(a) \sim_{f(c)} f(b)
\imp a \sim_c b)$.

\medbreak

(iv)

Consider any line $l:\L_1$ and points $a,b,c,d\from l$ such that
$\T(f(a),f(b),f(c),f(d))$.

\ind By theorem~2.27(i) $f(a) \apart f(b)$ and $f(c) \apart f(d)$,

\ind so $a \apart b$ and $c \apart d$,

\ind so by theorem~2.27(vi) $\T(a,b,c,d) \OR \T(b,a,c,d)$.

\ind Suppose $\T(b,a,c,d)$.

\iind Choose points $e_1,e_2$ such that $\B_4(e_1,b,a,e_2)$ and
$\B_4(e_2,c,d,e_2)$.

\iind Then $e_1,e_2 \in l$ and $f(e_1),f(a),f(b),f(c),f(d),f(e_2) \in f(l)$.

\iind Since $\B(e_1,b,a)$ and $f(b) \apart f(a)$, we have $f(e_1) \apart f(a)$,

\iind so $f(b) \sim_{f(a),f(l)} f(e_1) \OR f(b) \simapart_{f(a),f(l)} f(e_1)$.

\iind If $f(b) \simapart_{f(a),f(l)} f(e_1)$ then $\B(f(b),f(a),f(e_1))$, so
$\B(b,a,e_1)$, which is not true.

\iind So in fact $f(b) \sim_{f(a),f(l)} f(e_1)$,

\iind so by theorem~2.27(ix) $\T(f(a),f(b),f(a),f(e_1))$,

\iind so by theorem~2.27(ii) $\T(f(b),f(a),f(e_1),f(a))$.

\iind Since $\B(e_1,a,e_2)$ and $f(e_1) \apart f(a)$, we have $f(e_1) \apart
f(e_2)$,

\iind so $f(a) \sim_{f(e_1),f(l)} f(e_2) \OR f(a) \simapart_{f(e_1),f(l)}
f(e_2)$.

\iind If $f(a) \simapart_{f(e_1),f(l)} f(e_2)$ then $\B(f(a),f(e_1),f(e_2))$,
so $\B(a,e_1,e_2)$, which is not true.

\iind So in fact $f(a) \sim_{f(e_1),f(l)} f(e_2)$,

\iind so by theorem~2.27(ix) $\T(f(e_1),f(a),f(e_1),f(e_2))$.

\iind Hence by theorem~2.27(v) $\T(f(b),f(a),f(e_1),f(e_2))$.

\iind Similarly from $\B_4(e_2,c,d,e_2)$ and $f(c) \apart f(d)$ we show
$\T(f(c),f(d),f(e_1),f(e_2))$.

\iind Hence by theorem~2.27(iv,v) $\T(f(b),f(a),f(c),f(d))$,

\iind which is impossible by theorem~2.27(vii).

\ind This refutes $\T(b,a,c,d)$.

\ind So in fact $\T(a,b,c,d)$.

This shows that $\forall l:\L_1\ \forall a,b,c,d\from l\
(\T(f(a),f(b),f(c),f(d)) \imp \T(a,b,c,d))$.

\medbreak

Assume from now on that $f$ is a monomorphism.

(v)

Consider any points $a,b,c:\P_1$.

\ind Suppose $a \sim_c b$.

\iind Choose a point $d:\P_1$ such that $\B(a,c,d)$ and $\B(b,c,d)$.

\iind Then $\B(f(a),f(c),f(d))$ and $\B(f(b),f(c),f(d))$,

\iind so $f(a) \sim_{f(c)} f(b)$.

\ind This shows that $a \sim_c b \imp f(a) \sim_{f(c)} f(b)$.

\ind Suppose $f(a) \sim_{f(c)} f(b)$.

\iind Then $f(a),f(b) \apart f(c)$,

\iind so, since $f$ is positively injective, $a,b \apart c$.

\iind Choose lines $l \equiv ac$ and $m \equiv bc$ in $\L_1$.

\iind Then $f(a),f(c) \in f(l)$ and $f(b),f(c) \in f(m)$.

\iind Choose a line $n:\L_2$ such that $f(a) \sim_{f(c),n} f(b)$.

\iind Then $f(a),f(b),f(c) \in n$,

\iind so $f(l) = n = f(m)$,

\iind so, since $f$ is positively injective, $l=m$,

\iind so $a,b,c \in l$,

\iind so $a \sim_{cl} b \OR a \simapart_{cl} b$.

\iind Suppose $a \simapart_{cl} b$.

\iiind This means $\B(a,c,b)$,

\iiind so $\B(f(a),f(c),f(b))$,

\iiind contradicting the fact that $f(a) \sim_{f(c),n} f(b)$.

\iind This rules out the case $a \simapart_{cl} b$,

\iind so $a \sim_{cl} b$, so $a \sim_c b$.

\ind This shows that $f(a) \sim_{f(c)} f(b) \imp a \sim_c b$.

This shows that $\forall a,b,c:\P_1\ (a \sim_c b \iff f(a) \sim_{f(c)} f(b))$.

\medbreak

(vi)

Consider any points $a,b,c,d:\P_1$ such that $\T(a,b,c,d)$.

\ind Choose points $e,e':\P_1$ such that $\B(e,a,b)$ and $\B(a,b,e')$ and
$\B(e,c,d)$ and $\B(c,d,e')$.

\ind Then $\B(f(e),f(a),f(b))$ and $\B(f(a),f(b),f(e'))$ and
$\B(f(e),f(c),f(d))$ and $\B(f(c),f(d),f(e'))$,

\ind so $\T(f(a),f(b),f(c),f(d))$.

This shows that $\forall a,b,c,d:\P_1\ (\T(a,b,c,d) \imp
\T(f(a),f(b),f(c),f(d)))$.

Consider any points $a,b,c,d:\P_1$ such that $\T(f(a),f(b),f(c),f(d))$.

\ind By theorem~2.27(i) $f(a) \apart f(b)$ and $f(c) \apart f(d)$ and
$f(a)f(b) = f(c)f(d)$,

\ind so $a \apart b$ and $c \apart d$ and $f(ab) = f(a)f(b) = f(c)f(d) =
f(cd)$,

\ind so $ab = cd$,

\ind so by theorem~2.27(vi) $\T(a,b,c,d) \OR \T(b,a,c,d)$.

\ind If $\T(b,a,c,d)$, then, as just shown, $\T(f(b),f(a),f(c),f(d))$,
contrary to theorem~2.27(vii);

\ind so in fact $\T(a,b,c,d)$.

This shows that $\forall a,b,c,d:\P_1\ (\T(f(a),f(b),f(c),f(d)) \imp
\T(a,b,c,d))$. \qed }

\theorem 7.12. If $f:\iogeom{_1}\to\iogeom{_2}$ is a homomorphism of
incidence-order geometries then

\item{(i)} $\forall P:\Pl_1\ \forall l:\L_1\ \forall a,b:\P_1\
(l \liesin P \and f(a),f(b) \out f(l) \and a \simapart_{lP} b \imp f(a)
\simapart_{f(l),f(P)} f(b))$

\item{(ii)} $\forall P:\Pl_1\ \forall l:\L_1\ \forall a,b:\P_1\
(l \liesin P \and a,b \in P \and f(a) \sim_{f(l),f(P)} f(b) \imp a \sim_{lP}
b)$.

\medskip\f
Moreover if $f$ is a monomorphism then

\item{(iii)} $\forall P:\Pl_1\ \forall l:\L_1\ \forall a,b:\P_1\
(l \liesin P \imp (a \simapart_{lP} b \iff f(a) \simapart_{f(l),f(P)} f(b)))$

\item{(iv)} $\forall P:\Pl_1\ \forall l:\L_1\ \forall a,b:\P_1\
(l \liesin P \imp (a \sim_{lP} b \iff f(a) \sim_{f(l),f(P)} f(b)))$.

\indentedlayout{

\proof

(i)

Consider any plane $P:\Pl_1$, any line $l:\L_1$, and any points $a,b:\P_1$, such
that $l \liesin P$ and $f(a),f(b) \out f(l)$ and $a \simapart_{lP} b$.

\ind Then $a,b \in P$, so $f(a),f(b) \in f(P)$.

\ind Choose a point $c:\P_1$ such that $c \in l$ and $\B(a,c,b)$.

\ind Then $f(c) \in f(l)$,

\ind so $f(a),f(b) \apart f(c)$,

\ind so by theorem~7.11(i) $\B(f(a),f(c),f(b))$,

\ind so $f(a) \simapart_{f(l),f(P)} f(b)$.

This shows that $\forall P:\Pl_1\ \forall l:\L_1\ \forall a,b:\P_1\ (l \liesin P
\and f(a),f(b) \out f(l) \and a \simapart_{lP} b \imp f(a) \simapart_{f(l),f(P)}
f(b))$.

\medbreak

(ii)

Consider any plane $P:\Pl_1$, any line $l:\L_1$, and any points $a,b:\P_1$, such
that $l \liesin P$ and $a,b \in P$ and $f(a) \sim_{f(l),f(P)} f(b)$.

\ind Then $f(a),f(b) \out f(l)$,

\ind so $a,b \out l$,

\ind so $a \sim_{lP} b \OR a \simapart_{lP} b$.

\ind If $a \simapart_{lP} b$ then by part~(i) $f(a) \simapart_{f(l),f(P)}
f(b)$, which is not so.

\ind Thus in fact $a \sim_{lP} b$.

This shows that $\forall P:\Pl_1\ \forall l:\L_1\ \forall a,b:\P_1\ (l \liesin P
\and a,b \in P \and f(a) \sim_{f(l),f(P)} f(b) \imp a \sim_{lP} b)$.

\medbreak

Assume from now on that $f$ is a monomorphism.

(iii, left to right)

Consider any plane $P:\Pl_1$, any line $l:\L_1$, and any points $a,b:\P_1$, such
that $l \liesin P $ and $a \simapart_{lP} b$.

\ind Then $a,b \out l$,

\ind so $f(a),f(b) \out f(l)$,

\ind so by part~(i) $f(a) \simapart_{f(l),f(P)} f(b)$.

This shows that $\forall P:\Pl_1\ \forall l:\L_1\ \forall a,b:\P_1\ (l \liesin P
\imp (a \simapart_{lP} b \imp f(a) \simapart_{f(l),f(P)} f(b)))$.

\medbreak

(iv)

Consider any plane $P:\Pl_1$, any line $l:\L_1$, and any points $a,b:\P_1$, such
that $l \liesin P$.

\ind Suppose $a \sim_{lP} b$.

\iind By theorem~2.17(i) choose a point $c:\P_1$ such that $a \simapart_{lP} c$.
Then $b \simapart_{lP} c$ too.

\iind Then by part~(iii, left to right) $f(a),f(b) \simapart_{f(l),f(P)} f(c)$,

\iind so $f(a) \sim_{f(l),f(P)} f(b)$.

\ind This shows that $a \sim_{lP} b \imp f(a) \sim_{f(l),f(P)} f(b)$.

\ind Conversely suppose $f(a) \sim_{f(l),f(P)} f(b)$.

\iind Then $f(a),f(b) \in f(P)$,

\iind so $a,b \in P$,

\iind so by part~(ii) $a \sim_{lP} b$.

\ind This shows that $f(a) \sim_{f(l),f(P)} f(b) \imp a \sim_{lP} b$.

This shows that $\forall P:\Pl_1\ \forall l:\L_1\ \forall a,b:\P_1\ (l \liesin P
\imp (a \sim_{lP} b \iff f(a) \sim_{f(l),f(P)} f(b)))$.

\medbreak

(iii, right to left)

Consider any plane $P:\Pl_1$, any line $l:\L_1$, and any points $a,b:\P_1$, such
that $l \liesin P$ and $f(a) \simapart_{f(l),f(P)} f(b)$.

\ind Then $f(a),f(b) \in f(P)$ and $f(a),f(b) \out f(l)$,

\ind so $a,b \in P$ and $a,b \out l$,

\ind so $a \sim_{lP} b \OR a \simapart_{lP} b$.

\ind If $a \sim_{lP} b$ then by part~(iv) $f(a) \sim_{f(l),f(P)} f(b)$, which
is not so.

\ind Thus in fact $a \simapart_{lP} b$.

This shows that $\forall P:\Pl_1\ \forall l:\L_1\ \forall a,b:\P_1\ (l \liesin P
\imp (f(a) \simapart_{f(l),f(P)} f(b) \imp a \simapart_{lP} b))$. \qed }

\theorem 7.13. If $f:\iogeom{_1}\to\iogeom{_2}$ is a homomorphism of
incidence-order geometries then

\item{(i)} $\forall P:\Pl_1\ \forall a,b:\P_1\ (f(a),f(b) \out f(P) \and a
\simapart_P b \imp f(a) \simapart_{f(P)} f(b))$

\item{(ii)} $\forall P:\Pl_1\ \forall a,b:\P_1\ (f(a) \sim_{f(P)} f(b)
\imp a \sim_P b)$.

\medskip\f
Moreover if $f$ is a monomorphism then

\item{(iii)} $\forall P:\Pl_1\ \forall a,b:\P_1\ (a \simapart_P b \iff f(a)
\simapart_{f(P)} f(b))$

\item{(iv)} $\forall P:\Pl_1\ \forall a,b:\P_1\ (a \sim_P b \iff f(a)
\sim_{f(P)} f(b))$.

\indentedlayout{

\proof

(i)

Consider any plane $P:\Pl_1$ and any points $a,b:\P_1$ such that $f(a),f(b) \out
f(P)$ and $a \simapart_P b$.

\ind Choose a point $c:\P_1$ such that $c \in P$ and $\B(a,c,b)$.

\ind Then $f(c) \in f(P)$,

\ind so $f(a),f(b) \apart f(c)$,

\ind so by theorem~7.11(i) $\B(f(a),f(c),f(b))$,

\ind so $f(a) \simapart_{f(P)} f(b)$.

This shows that $\forall P:\Pl_1\ \forall a,b:\P_1\ (f(a),f(b) \out f(P) \and a
\simapart_P b \imp f(a) \simapart_{f(P)} f(b))$.

\medbreak

(ii)

Consider any plane $P:\Pl_1$ and any points $a,b:\P_1$ such that $f(a)
\sim_{f(P)} f(b)$.

\ind Then $f(a),f(b) \out f(P)$,

\ind so $a,b \out P$,

\ind so $a \sim_P b \OR a \simapart_P b$.

\ind If $a \simapart_P b$ then by part~(i) $f(a) \simapart_{f(P)} f(b)$, which
is not so.

\ind Thus $a \sim_P b$.

This shows that $\forall P:\Pl_1\ \forall a,b:\P_1\ (f(a) \sim_{f(P)} f(b) \imp
a \sim_P b)$.

\medbreak

Assume from now on that $f$ is a monomorphism.

(iii, left to right)

Consider any plane $P:\Pl_1$ and any points $a,b:\P_1$ such that $a \simapart_P
b$.

\ind Then $a,b \out P$,

\ind so $f(a),f(b) \out f(P)$,

\ind so by part~(i) $f(a) \simapart_{f(P)} f(b)$.

This shows that $\forall P:\Pl_1\ \forall a,b:\P_1\ (a \simapart_P b \imp f(a)
\simapart_{f(P)} f(b))$.

\medbreak

(iv)

Consider any plane $P:\Pl_1$ and any points $a,b:\P_1$ such that $a \sim_P b$.

\ind Choose a point $c:\P_1$ such that $a \simapart_P c$. Then $b \simapart_P
c$ too.

\ind Then by part~(iii, left to right) $f(a),f(b) \simapart_{f(P)} f(c)$,

\ind so $f(a) \sim_{f(P)} f(b)$.

This shows that $\forall P:\Pl_1\ \forall a,b:\P_1\ (a \sim_P b \imp f(a)
\sim_{f(P)} f(b))$.

The converse is already done in part~(ii).

\medbreak

(iii, right to left)

Consider any plane $P:\Pl_1$ and any points $a,b:\P_1$ such that $f(a)
\simapart_{f(P)} f(b)$.

\ind Then $f(a),f(b) \out f(P)$,

\ind so $a,b \out P$,

\ind so $a \sim_P b \OR a \simapart_P b$.

\ind If $a \sim_P b$ then by part~(iv) $f(a) \sim_{f(P)} f(b)$, which is not so,

\ind so in fact $a \simapart_P b$.

This shows that $\forall P:\Pl_1\ \forall a,b:\P_1\ (f(a) \simapart_{f(P)} f(b)
\imp a \simapart_P b)$. \qed }

\theorem 7.14. If $f:\iogeom{_1}\to\iogeom{_2}$ is a monomorphism of
incidence-order geometries, where $\iogeom{_2}$ satisfies the closest-point
hypothesis (in the linear weak form, lwCPH), then

\smallskip

\item{} $\forall a,b,c:\Pl_1\ (c \out \seg ab \iff f(c) \out \seg{f(a)}{f(b)})$.

\indentedlayout{

\proof

Consider any points $a,b,c:\P_1$.

\ind Suppose $c \out \seg ab$.

\iind Choose a plane $P:\Pl_1$ such that $c \simapart_P a,b$.

\iind By theorem~7.13(iii) $f(c) \simapart_{f(P)} f(a),f(b)$,

\iind so $f(c) \out \seg{f(a)}{f(b)}$.

\ind This shows that $c \out \seg ab \imp f(c) \out \seg{f(a)}{f(b)}$.

\ind Conversely suppose $f(c) \out \seg{f(a)}{f(b)}$.

\iind By theorem~2.40(iv) $f(c) \apart f(a),f(b)$, so $c \apart a,b$,

\iind so choose a point $d:\P_1$ such that $\B(c,d,a)$.

\iind By theorem~2.19(i) choose a plane $R$ such that $R \meets_d ca$.

\iind Then $c,a \out R$, so $c \simapart_R a$,

\iind so by theorem~2.15(i) $a \apart b \OR c \simapart_R b$.

\iind If $c \simapart_R b$ then $c \out \seg ab$.

\iind Suppose $a \apart b$.

\iiind By theorem~2.19(i) choose planes $P,Q:\Pl_1$ such that $P \meets_a
ab$ and $Q \meets_b ab$.

\iiind Then $b \out P$ and $a \out Q$,

\iiind and $c \out P;ab$ and $c \out Q;ab$.

\iiind If $c \out P$ then $c \sim_P b \OR c \simapart_P b$, and if $c \out Q$
then $c \sim_Q a \OR c \simapart_Q a$.

\iiind Suppose $c \sim_P b$ and $c \sim_Q a$.

\iiiind Then by theorem~7.13(iv) $f(c) \sim_{f(P)} f(b)$ and $f(c) \sim_{f(Q)}
f(a)$.

\iiiind Since $P \meets_a ab$ this means $ab \liesout P$ and $a \in P$,

\iiiind so by theorem~7.8(ii) $f(ab) \liesout f(P)$, and also $f(a)
\in f(P),f(ab)$,

\iiiind so $f(P) \meets_{f(a)} f(ab)$,

\iiiind and similarly $f(Q) \meets_{f(b)} f(ab)$.

\iiiind Hence by theorem~2.42 (using lwCPH) $f(c) \out f(ab)$,

\iiiind so $c \out ab$,

\iiiind so by theorem~2.40(i) $c \out \seg ab$.

\iiind This shows that $c \sim_P b \and c \sim_Q a \imp c \out \seg ab$.

\iiind If $c \simapart_P b$ or $c \simapart_Q a$ then by theorem~2.44 $c \out
\seg ab$.

\iiind If $c \out ab$ then by theorem~2.40(i) $c \out \seg ab$.

\iiind Thus in all cases $c \out \seg ab$.

\iind This shows that $a \apart b \imp c \out \seg ab$.

\iind Thus in both cases $c \out \seg ab$.

\ind This shows that $f(c) \out \seg{f(a)}{f(b)} \imp c \out \seg ab$.

This shows that $\forall a,b,c:\Pl_1\ (c \out \seg ab \iff f(c) \out
\seg{f(a)}{f(b)})$. \qed }

\theorem 7.15. If $f:\iogeom{_1}\to\iogeom{_2}$ is a monomorphism of
incidence-order geometries such that $\forall l:\L_1\ \forall a':\P_2\ (a' \from
f(l) \imp \exists a:\P_1\ a' = f(a))$ then $f$ is an isomorphism.

\indentedlayout{

\proof

Consider any plane $P:\Pl_1$ and any point $a':\P_2$ such that $a' \in f(P)$.

\ind Choose contralinear points $b_1,b_2,b_3:\P_1$ such that $b_1,b_2,b_3 \in
P$.

\ind By theorem~7.7(iv) $f(b_1),f(b_2),f(b_3)$ are contralinear and
$f(b_1),f(b_2),f(b_3) \in f(P)$.

\ind By theorem~1.5(v) $a' \out f(b_1)f(b_2);f(b_1)f(b_3);f(b_2)f(b_3)$,

\ind i.e., $a' \out f(b_1b_2);f(b_1b_3);f(b_2b_3)$,

\ind so choose a line $l:\L_1$ as $b_1b_2$ or $b_1b_3$ or $b_2b_3$, such that
$a' \out f(l)$.

\ind This gives $l \liesin P$.

\ind By theorem~1.4(ii) choose a point $c_1:\P_1$ such that $c_1 \in P$ but $c_1
\out l$.

\ind By theorem~2.17(i) choose a point $c_2:\P_1$ such that $c_1 \simapart_{lP}
c_2$.

\ind Then by theorem~7.12(iii) $f(c_1) \simapart_{f(l),f(P)} f(c_2)$,

\ind so $a' \simapart_{f(l),f(P)} f(c_1);f(c_2)$,

\ind so choose a point $c:\P_1$ as $c_1$ or $c_2$, such that
$a' \simapart_{f(l),f(P)} f(c)$.

\ind Choose a point $d':\P_2$ such that $d' \in f(l)$ and $\B(a',d',f(c))$.

\ind By hypothesis choose a point $d:\P_1$ such that $d' = f(d)$.

\ind We have $f(c) \apart f(d)$, so $c \apart d$,

\ind so $a' \in f(c)f(d) = f(cd)$,

\ind so by hypothesis $\exists a:\P_1\ a' = f(a)$.

This shows that $\forall P:\Pl_1\ \forall a':\P_2\ (a' \in f(P) \imp \exists
a:\P\ a' = f(a))$.~(1)

Consider any point $a':\P_2$.

\ind Choose contraplanar points $b_1,b_2,b_3,b_4:\P_1$.

\ind By theorem~7.7(v) $f(b_1),f(b_2),f(b_3),f(b_4)$ are contraplanar,

\ind so by theorem~1.15(v) $a' \out
f(b_1)f(b_2)f(b_3);f(b_1)f(b_2)f(b_4);f(b_1)f(b_3)f(b_4); \allowbreak
f(b_2)f(b_3)f(b_4)$,

\ind i.e., $a' \out f(b_1b_2b_3);f(b_1b_2b_4);f(b_1b_3b_4);f(b_2b_3b_4)$,

\ind so choose a plane $P:\Pl_1$ as $b_1b_2b_3$ or $b_1b_2b_4$ or $b_1b_3b_4$
or $b_2b_3b_4$, such that $a' \out f(P)$.

\ind By theorem~1.4(iv) choose a point $c_1:\P_1$ such that $c_1 \out P$,

\ind and by theorem~2.14(i) choose a point $c_2:\P_1$ such that $c_1 \simapart_P
c_2$.

\ind Then by theorem~7.13(iii) $f(c_1) \simapart_{f(P)} f(c_2)$,

\ind so $a' \simapart_{f(P)} f(c_1);f(c_2)$,

\ind so choose a point $c:\P_1$ as $c_1$ or $c_2$ such that $a' \simapart_{f(P)}
f(c)$.

\ind Choose a point $d':\P_2$ such that $d' \in f(P)$ and $\B(a',d',f(c))$.

\ind By (1) choose a point $d:\P_1$ such that $d' = f(d)$.

\ind Then $f(c) \apart f(d)$, so $c \apart d$,

\ind so $a' \in f(c)f(d) = f(cd)$,

\ind so by hypothesis $\exists a:\P_1\ a' = f(a)$.

This shows that $\forall a':\P_2\ \exists a:\P_1\ a' = f(a)$, i.e., $f$ is
surjective on points.~(2)

Consider any line $l':\L_2$.

\ind Choose separate points $a',b':\P_2$ such that $a',b' \in l'$.

\ind By (2) choose points $a,b:\P_1$ such that $a' = f(a)$ and $b' = f(b)$.

\ind Then $a \apart b$ and $l'= a'b' = f(ab)$,

\ind so $\exists l:\L_1\ l' = f(l)$.

This shows that $\forall l':\L_2\ \exists l:\L_1\ l' = f(l)$, i.e., $f$ is
surjective on lines.

Consider any plane $P':\Pl_2$.

\ind Choose contralinear points $a',b',c':\P_2$ such that $a',b',c' \in P'$.

\ind By (2) choose points $a,b,c:\P_1$ such that $a' = f(a)$ and $b' = f(b)$
and $c' = f(c)$.

\ind By theorem~7.7(ii) $a,b,c$ are contralinear and $P'= a'b'c' = f(abc)$,

\ind so $\exists P:\Pl_1\ P' = f(P)$.

This shows that $\forall P':\Pl_2\ \exists P:\Pl_1\ P' = f(P)$, i.e., $f$ is
surjective on planes.

Thus $f$ is surjective and so is an isomorphism. \qed }

\theorem 7.16.

\item{(i)} If $f:\iocgeom{_1}\to\iocgeom{_2}$ is a homomorphism of
incidence-order-congruence geometries then $f$ is a monomorphism iff $f$ is
positively injective on points, i.e., $\forall a,b:\P_1\ (a \apart b \imp f(a)
\apart f(b))$.

\smallskip

\item{(ii)} If $f:\iocgeom{_1}\to\iocgeom{_2}$ is a monomorphism of
incidence-order-congruence geometries then

\itemitem{(a)} $\forall l,m:\L_1\ \forall a:\P_1\ (l \perp_a m \iff
f(l) \perp_{f(a)} f(m))$,

\itemitem{(b)} $\forall P:\Pl_1\ \forall l:\L_1\ \forall a:\P_1\ (P
\perp_a l \iff f(P) \perp_{f(a)} f(l))$.

\indentedlayout{

\proof

Consider any homomorphism $f$ that is positively injective on points.

\ind Consider any line $l:\L_1$ and any plane $P:\Pl_1$, such that $l
\liesin P$.

\iind Choose separate points $a,b:\P_1$ such that $a,b \in l,P$.

\iind Then $f(a) \apart f(b)$,

\iind and $f(a),f(b) \in f(l),f(P)$,

\iind so $f(l) \liesin f(P)$.

\ind This shows that $\forall l:\L_1\ \forall P:\Pl_1\ (l \liesin
P \imp f(l) \liesin f(P))$.~(1)

\medbreak

\ind Consider any points $a,b,c:\P_1$ such that $\B(a,b,c)$.

\iind Define $l \equiv ab$.

\iind Then $a,b,c \in l$ and $\apart\!(a,b,c)$,

\iind so $f(a),f(b),f(c) \in f(l)$ and $\apart\!(f(a),f(b),f(c))$,

\iind so by axiom~2.6 $\B(f(a),f(b),f(c)) \OR \B(f(c),f(a),f(b)) \OR
\B(f(b),f(c),f(a))$.

\iind If $\B(f(c),f(a),f(b))$ then $\B(c,a,b)$, which is not true.

\iind If $\B(f(b),f(c),f(a))$ then $\B(b,c,a)$, which is not true.

\iind So in fact $\B(f(a),f(b),f(c))$.

\ind This shows that $\forall a,b,c:\P_1\ (\B(a,b,c) \imp
\B(f(a),f(b),f(c)))$.~(2)

\medbreak

\ind Consider any points $a,b,c,d:\P_1$ such that $\seg ab \shorter
\seg cd$.

\iind By theorem~4.4(i) $c \apart d$,

\iind so $f(c) \apart f(d)$,

\iind so by theorem~4.4(v) $f(a) \apart f(b) \OR
\seg{f(a)}{f(b)} \shorter \seg{f(c)}{f(d)}$.

\iind Suppose $f(a) \apart f(b)$.

\iiind Then $a \apart b$.

\iiind By theorem~4.3(iv) choose a point $e:\P_1$ such that $d \sim_c e$
and $\seg ab \cong \seg ce$.

\iiind Then $\seg ce \cong \seg ab \shorter \seg cd$,

\iiind so by theorem~4.3(v) $\B(c,e,d)$,

\iiind so, by (2), $\B(f(c),f(e),f(d))$,

\iiind so by theorem~4.3(ii) $\seg{f(a)}{f(b)} \cong \seg{f(c)}{f(e)}
\shorter \seg{f(c)}{f(d)}$.

\iind This shows that $f(a) \apart f(b) \imp \seg{f(a)}{f(b)} \shorter
\seg{f(c)}{f(d)}$.

\iind Thus in either case $\seg{f(a)}{f(b)} \shorter \seg{f(c)}{f(d)}$.

\ind This shows that $\forall a,b,c,d:\P_1\ (\seg ab \shorter
\seg cd \imp \seg{f(a)}{f(b)} \shorter \seg{f(c)}{f(d)})$.~(3)

\medbreak

\ind Consider any lines $l,m:\L_1$ and any point $a:\P_1$ such that $l \perp_a
m$.

\iind Then $a \in l,m$,

\iind so $f(a) \in f(l),f(m)$.

\iind Choose points $b\from l$ and $c\from m$ such that $b,c \apart a$.

\iind Then $\angle bac$ is right.

\iind By axiom~4.2 choose a point $b^*:\P_1$ such that $\B(b,a,b^*)$ and
$\seg ab \cong \seg a{b^*}$.

\iind Then $\angle bac \cong \angle{b^*}ac$,

\iind so by theorem~4.25(ii) (side-angle-side) $\seg bc \cong \seg{b^*}c$,

\iind so $\seg{f(b)}{f(c)} \cong \seg{f(b^*)}{f(c)}$.

\iind We also have $\seg{f(a)}{f(b)} \cong \seg{f(a)}{f(b^*)}$.

\iind Thus $\triangle{f(b)f(a)f(c)} \cong \triangle{f(b^*)f(a)f(c)}$.

\iind Since $f$ is positively injective on points, $f(b),f(b^*),f(c) \apart
f(a)$.

\iind So by theorem~4.24(ii) (side-side-side) $\angle{f(b)f(a)f(c)} \cong
\angle{f(b^*)f(a)f(c)}$.

\iind Also, by (2), $\B(f(b),f(a),f(b^*))$,

\iind so $\angle{f(b)f(a)f(c)}$ is right.

\iind Now, $f(b) \in f(l)$ and $f(c) \in f(m)$,

\iind so $f(l) \perp_{f(a)} f(m)$.

\ind This shows that $\forall l,m:\L_1\ \forall a:\P_1\ (l \perp_a m
\imp f(l) \perp_{f(a)} f(m))$.~(4)

\medbreak

\ind Consider any point $a:\P_1$ and any line $l:\L_1$ such that $a
\out l$.

\iind By theorem~4.42 choose the point $b\from l$ such that $ab \perp_b l$.

\iind By (4), $f(ab) \perp_{f(b)} f(l)$,

\iind so by theorem~4.41(ii) $f(ab) \meets_{f(b)} f(l)$.

\iind Now $a \apart b$, so $f(a) \apart f(b)$,

\iind and $f(a) \in f(ab)$, so $f(a) \out f(l)$.

\ind This shows that $ \forall a:\P_1\ \forall l:\L_1\
(a \out l \imp f(a) \out f(l))$.~(5)

\medbreak

\ind Consider any separate lines $l,m:\L_1$.

\iind By theorem~1.1(i) choose a point $a:\P_1$ such that $a \in l$ and
$a \out m$.

\iind Then $f(a) \in f(l)$, and, by (5), $f(a) \out f(m)$,

\iind so $f(l) \apart f(m)$.

\ind This shows that $\forall l,m:\L_1\ (l \apart m \imp f(l) \apart
f(m))$.~(6)

\medbreak

\ind Consider any plane $P:\Pl_1$, any line $l:\L_1$, and any point $a:\P_1$
such that $P \perp_a l$.

\iind Then $a \in P,l$,

\iind so by theorem~1.10(vi) choose separate lines $m,n:\L_1$ such that $a \in
m,n$ and $m,n \liesin P$.

\iind By theorem~4.49(iv) $m,n \perp_a l$,

\iind so by (4) $f(m),f(n) \perp_{f(a)} f(l)$.

\iind By (6), $f(m) \apart f(n)$,

\iind and by (1) $f(m),f(n) \liesin f(P)$.

\iind Hence by theorem~4.55(ii) $f(P) \perp_{f(a)} f(l)$.

\ind This shows that $\forall P:\Pl_1\ \forall
l:\L_1\ \forall a:\P_1\ (P \perp_a l \imp f(P) \perp_{f(a)} f(l))$.~(7)

\medbreak

\ind Consider any point $a:\P_1$ and any plane $P:\Pl_1$ such that $a
\out P$.

\iind By theorem~4.52 choose the point $b \apart a$ such that $P \perp_b ab$.

\iind Then $b \in P$.

\iind By (7), $f(P) \perp_{f(b)} f(ab)$,

\iind so by theorem~4.49(ii) $f(P) \meets_{f(b)} f(ab)$.

\iind Now $a \apart b$, so $f(a) \apart f(b)$,

\iind and $f(a) \in f(ab)$, so $f(a) \out f(P)$.

\ind This shows that $ \forall a:\P_1\ \forall P:\Pl_1\ (a \out P \imp f(a)
\out f(P))$.~(8)

\medbreak

\ind Consider any separate planes $P,Q:\Pl_1$.

\iind By theorem~1.1(iii) choose a point $a:\P_1$ such that $a \in P$ and
$a \out Q$.

\iind Then $f(a) \in f(P)$, and, by (8), $f(a) \out f(Q)$,

\iind so $f(P) \apart f(Q)$.

\ind This shows that $\forall P,Q:\Pl_1\ (P \apart Q \imp f(P) \apart
f(Q))$.~(9)

\medbreak

\ind Consider any lines $l,m:\L_1$ and any point $a:\P_1$ and such that
$f(l) \perp_{f(a)} f(m)$.

\iind Then $f(a) \in f(l),f(m)$,

\iind so by (5) $a \in l,m$.

\iind Choose a point $b\from l$ and a point $c\from m$ such that $b,c \apart
a$.

\iind Then $f(b) \in f(l)$ and $f(c) \in f(m)$ and
$f(b),f(c) \apart f(a)$.

\iind By axiom~4.2 choose a point $b^*$ such that $\B(b,a,b^*)$ and $\seg ab
\cong \seg a{b^*}$.

\iind Then by (2) $\B(f(b),f(a),f(b^*))$,

\iind and $\seg{f(a)}{f(b)} \cong \seg{f(a)}{f(b^*)}$.

\iind Since $f(l) \perp_{f(a)} f(m)$, $\angle{f(b)}{f(a)}{f(c)}$ is right,

\iind so $\angle{f(b)}{f(a)}{f(c)} \cong \angle{f(b^*)}{f(a)}{f(c)}$,

\iind so by theorem~4.25(ii) (side-angle-side) $\triangle{f(b)}{f(a)}{f(c)}
\cong \triangle{f(b^*)}{f(a)}{f(c)}$,

\iind so $\seg{f(b)}{f(c)} \cong \seg{f(b^*)}{f(c)}$,

\iind so by (3) $\seg bc \cong \seg{b^*}c$,

\iind so $\triangle bac \cong \triangle{b^*}ac$,

\iind so by theorem~4.24(ii) (side-side-side) $\angle bac \cong \angle{b^*}ac$,

\iind so $\angle bac$ is right,

\iind so $l \perp_a m$.

\ind This shows that $\forall l,m:\L_1\ \forall a:\P_1\ (f(l) \perp_{f(a)}
f(m) \imp l \perp_a m)$.~(10)

\medbreak

\ind Consider any plane $P:\Pl_1$, any line $l:\L_1$, and any point $a:\P_1$,
such that $f(P) \perp_{f(a)} f(l)$.

\iind Then $f(a) \in f(P),f(l)$,

\iind so, by (5) and (8), $a \in P,l$.

\iind By theorem~1.10(vi) choose separate lines $m,n:\L_1$ such that $a \in
m,n$ and $m,n \liesin P$.

\iind Then $f(a) \in f(m),f(n)$,

\iind and by (1) $f(m),f(n) \liesin f(P)$,

\iind so by theorem~4.49(iv) $f(m),f(n) \perp_{f(a)} f(l)$,

\iind so by (10) $m,n \perp_a l$,

\iind so by theorem~4.55(ii) $P \perp_a l$.

\ind This shows that $\forall P:\Pl_1\ \forall l:\L_1\ \forall a:\P_1\ (f(P)
\perp_{f(a)} f(l) \imp P \perp_a l)$.~(11)

\medbreak

\ind We have shown in (6) and (9) that $f$ is positively injective on lines and
planes,

\ind so $f$ is a monomorphism.

\ind From (4) and (10) we have condition~(a).

\ind From (7) and (11) we have condition~(b).

This shows that any homomorphism that is positively injective on points is a
monomorphism and satisfies conditions~(a,b).

Any monomorphism is positively injective on points and so satisfies
conditions~(a,b).

This proves all parts of the theorem. \qed }

\theorem 7.17. If $f:\iocgeom{_1}\to\iocgeom{_2}$ is a homomorphism of
incidence-order-congruence geometries then

\item{(i)} $\forall a,b,c,a',b',c':\P_1\ (f(a),f(c) \apart f(b) \and
f(a'),f(c') \apart f(b') \and \angle{f(a)}{f(b)}{f(c)} \smaller
\angle{f(a')}{f(b')}{f(c')} \imp \angle abc \smaller \angle{a'}{b'}{c'})$

\smallskip\f
and if $\exists a,b:\P_1\ f(a) \apart f(b)$ then

\smallskip

\item{(ii)} $\forall l:\L_1\ \forall P:\P_1\ (l \liesin P \imp f(l) \liesin
f(P))$

\item{(iii)} $\forall l,m:\L_1\ \forall a:\P_1\ (l \perp_a m \imp f(l)
\perp_{f(a)} f(m))$

\item{(iv)} $\forall P:\Pl_1\ \forall l:\L_1\ \forall a:\P_1\ (P \perp_a l
\imp f(P) \perp_{f(a)} f(l))$

\item{(v)} $\forall l:\L_1\ \forall a:\P_1\ \pi_{f(l)}(f(a)) = f(\pi_l(a))$

\item{(vi)} if $\iocgeom{_1}$ is Euclidean then $f$ is a monomorphism

\item{(vii)} if $\iocgeom{_1}$ is Archimedean then $f$ is a monomorphism.

\smallskip\f
If $f$ is a monomorphism then

\smallskip

\item{(viii)} $\forall a,b,c,a',b',c':\P_1\ (f(a),f(c) \apart f(b) \and
f(a'),f(c') \apart f(b') \imp (\angle{f(a)}{f(b)}{f(c)} \smaller
\angle{f(a')}{f(b')}{f(c')} \iff \angle abc \smaller \angle{a'}{b'}{c'}))$

\item{(ix)} $\forall^\# a,b\ \forall^\# c,d\ \forall e\ (\seg ab + \seg cd \equiv \seg ae \iff
\seg{f(a)}{f(b)} + \seg{f(c)}{f(d)} \equiv \seg{f(a)}{f(e)})$.

\indentedlayout{

\proof

(i)

Consider any points $a,b,c,a',b',c':\P_1$ such that $f(a),f(c) \apart f(b)$ and
$f(a'),f(c') \apart f(b')$ and $\angle{f(a)}{f(b)}{f(c)} \smaller
\angle{f(a')}{f(b')}{f(c')}$.

\ind Then $a,c \apart b$ and $a',c' \apart b'$,

\ind so $\angle{f(a)}{f(b)}{f(c)}$, $\angle{f(a')}{f(b')}{f(c')}$, $\angle
abc$, $\angle{a'}{b'}{c'}$ are angles.

\ind By theorem~4.3(iv) choose the points $a^*,c^*:\P_1$ such that $a^*
\sim_{b'} a'$ and $c^* \sim_{b'} c'$ and $\seg{b'}{a^*} \cong \seg ba$ and
$\seg{b'}{c^*} \cong \seg bc$.

\ind Then $\seg{f(b')}{f(a^*)} \cong \seg{f(b)}{f(a)}$ and
$\seg{f(b')}{f(c^*)} \cong \seg{f(b)}{f(c)}$,

\ind so by theorem~4.4(v) $f(b') \apart f(a^*),f(c^*)$,

\ind so by theorem~7.11(ii) $f(a^*) \sim_{f(b')} f(a')$ and $f(c^*)
\sim_{f(b')} f(c')$,

\ind so by theorem~2.62(iv) $\angle{f(a)}{f(b)}{f(c)} \smaller
\angle{f(a')}{f(b')}{f(c')} = \angle{f(a^*)}{f(b')}{f(c^*)}$,

\ind so by theorem~4.24(i) (side-side-side) $\seg{f(a)}{f(c)} \shorter
\seg{f(a^*)}{f(c^*)}$,

\ind so $\seg ac \shorter \seg{a^*}{c^*}$,

\ind so by theorem~4.25(i) (side-angle-side) and theorem~2.62(iv)
$\angle abc \smaller \angle{a^*}{b'}{c^*} = \angle{a'}{b'}{c'}$.

This shows that $\forall a,b,c,a',b',c':\P_1\ (f(a),f(c) \apart f(b) \and
f(a'),f(c') \apart f(b') \and \angle{f(a)}{f(b)}{f(c)} \smaller
\angle{f(a')}{f(b')}{f(c')} \imp \angle abc \smaller \angle{a'}{b'}{c'})$.

\medbreak

Now for parts~(ii--vii) assume $\exists a_0,b_0:\P_1\ f(a_0) \apart f(b_0)$,
and choose such points $a_0,b_0$.

Then $a_0 \apart b_0$.

Consider any points $a,b:\P_1$ such that $\seg ab \cong \seg{a_0}{b_0}$.

\ind Then $\seg{f(a)}{f(b)} \cong \seg{f(a_0)}{f(b_0)}$,

\ind so since $f(a_0) \apart f(b_0)$ theorem~4.4(v) gives $f(a) \apart f(b)$.

This shows that $\forall a,b:\P_1\ (\seg ab \cong \seg{a_0}{b_0} \imp f(a)
\apart f(b))$.~(1)

(ii)

Consider any line $l:\L_1$ and any plane $P:\P_1$ such that $l \liesin P$.

\ind Choose separate points $a,b^* \from l$.

\ind By axiom~4.2 choose a point $b:\P_1$ such that $\B(b^*,a,b)$ and $\seg
ab \cong \seg{a_0}{b_0}$.

\ind Then $a,b \in l,P$, so $f(a),f(b) \in f(l),f(P)$,

\ind and by (1) $f(a) \apart f(b)$,

\ind so $f(l) \liesin f(P)$.

This shows that $\forall l:\L_1\ \forall P:\P_1\ (l \liesin P \imp f(l) \liesin
f(P))$.

\medbreak

(iii)

Consider any lines $l,m:\L_1$ and any point $a:\P_1$ such that $l \perp_a m$.

\ind Choose points $b_1\from l$ and $c_1\from m$ such that
$b_1,c_1\apart a$.

\ind By axiom~4.2 choose points $b,c:\P_1$ such that $\B(b_1,a,b)$ and
$\B(c_1,a,c)$ and $\seg ab,\seg ac \cong \seg{a_0}{b_0}$,

\ind and by axiom~4.2 again choose a point $b^*:\P_1$ such that $\B(b,a,b^*)$
and $\seg a{b^*} \cong \seg{a_0}{b_0}$.

\ind Then $b,b^* \in l$ and $c \in m$.

\ind Since $l \perp_a m$, $\angle bac$ is right, i.e., $\angle bac
\cong \angle{b^*}ac$,

\ind so by theorem~4.25(ii) (side-angle-side) $\triangle bac \cong
\triangle{b^*}ac$,

\ind so $\seg bc \cong \seg{b^*}c$.

\ind Thus $\seg{f(a)}{f(b)} \cong \seg{f(a)}{f(b^*)}$
and $\seg{f(b)}{f(c)} \cong \seg{f(b^*)}{f(c)}$.

\ind By (1), $f(b),f(b^*),f(c) \apart f(a)$,

\ind and $f(a),f(b),f(b^*) \in f(l)$ and $f(c) \in f(m)$,

\ind so $f(b) \sim_{f(a),f(l)} f(b^*) \OR f(b) \simapart_{f(a),f(l)} f(b^*)$.

\ind Suppose $f(b) \sim_{f(a),f(l)} f(b^*)$.

\iind By theorem~4.3(iv) $f(b) = f(b^*)$.

\iind But, on the other hand, since $\B(b,a,b^*)$ and $f(b) \apart f(a)$,
the definition of an io-homomorphism gives $f(b) \apart f(b^*)$.

\iind This is a contradiction.

\ind This refutes $f(b) \sim_{f(a),f(l)} f(b^*)$.

\ind Thus $f(b) \simapart_{f(a),f(l)} f(b^*)$,

\ind i.e., $\B(f(b),f(a),f(b^*))$.

\ind Now, $\triangle{f(b)}{f(a)}{f(c)} \cong \triangle{f(b^*)}{f(a)}{f(c)}$,

\ind so by theorem~4.24(ii) (side-side-side) $\angle{f(b)}{f(a)}{f(c)} \cong
\angle{f(b^*)}{f(a)}{f(c)}$,

\ind so $\angle{f(b)}{f(a)}{f(c)}$ is right,

\ind so $f(l) \perp_{f(a)} f(m)$.

This shows that $\forall l,m:\L_1\ \forall a:\P_1\ (l \perp_a m \imp f(l)
\perp_{f(a)} f(m))$.

\medbreak

(iv)

Consider any plane $P:\Pl_1$, any line $l:\L_1$, and any point $a:\P_1$, such
that $P \perp_a l$.

\ind By theorem~1.10(vi) choose a line $m \liesin P$ such that $a \in m$.

\ind By theorem~4.44 choose the line $n \liesin P$ such that $m \perp_a n$.

\ind By theorem~4.49(iv) $m,n \perp_a l$.

\ind Then by part~(ii) $f(m),f(n) \liesin f(P)$,

\ind and by part~(iii) $f(m) \perp_{f(a)} f(n)$ and
$f(m),f(n) \perp_{f(a)} f(l)$,

\ind so by theorem~4.41(i) $f(m) \apart f(n)$,

\ind so by theorem~4.55(ii) $f(P) \perp_{f(a)} f(l)$.

This shows that $\forall P:\Pl_1\ \forall l:\L_1\ \forall a:\P_1\ (P \perp_a l
\imp f(P) \perp_{f(a)} f(l))$.

\medbreak

(v)

Consider any line $l\from\L_1$ and any point $a\from \P_1$.

\ind By theorem~4.64(i) choose the plane $P:\Pl_1$ such that $a \in P$ and
$P \perp_{\pi_l(a)} l$.

\ind Then $f(a) \in f(P)$ and by part~(iii) $f(P) \perp_{f(\pi_l(a))} f(l)$,

\ind so $\pi_{f(l)}(f(a)) = f(\pi_l(a))$.

This shows that $\forall l:\L_1\ \forall a:\P_1\ \pi_{f(l)}(f(a)) =
f(\pi_l(a))$.

\medbreak

(vi)

Suppose the geometry $\iocgeom{_1}$ is Euclidean.

\ind Consider any separate points $a,b:\P_1$.

\iind Choose the line $l \equiv ab:\L_1$.

\iind By theorem~1.4(iii) choose a point $c_1:\P_1$ such that $c_1 \out l$.

\iind By theorem~1.7(i) choose the plane $P \equiv abc_1 : \Pl_1$.

\iind Then $l \liesin P$, so by theorem~4.44 choose the line $m\liesin P$ such
that $l \perp_a m$.

\iind Choose a point $c_2 \from m$ such that $c_2 \apart a$,

\iind and by axiom~4.2 choose a point $c:\P_1$ such that $\B(c_2,a,c)$ and
$\seg ac \cong \seg{a_0}{b_0}$.

\iind By theorem~4.3(iv) choose the point $d$ such that $b \sim_a d$ and
$\seg{a_0}{b_0} \cong \seg ad$.

\iind Then $a,c \in m \liesin P$ and $a,b,d \in l \liesin P$.

\iind By theorem~4.41(ii) $l \meets_a m$,

\iind and since $b \apart a$ and $b \in l$ this gives $b \out m$,

\iind so $b \apart c$ and $bc \apart m$ and $bc \liesin P$,

\iind so since $c \in bc,m$ this means $bc \meets m$.

\iind By theorem~3.8(i) choose the line $n$ such that $d \in n$ and $bc
\preparallel n$.

\iind By theorem~3.4(xi) $n \liesin P$,

\iind so by theorem~3.4(ix) $n \meets m$,

\iind so choose a point $e \in n,m$.

\iind Now $f(d) \in f(l)$ and $f(a),f(c),f(e) \in f(m)$ and $f(d),f(e)
\in f(n)$,

\iind and by part~(iii) $f(l) \perp_{f(a)} f(m)$,

\iind so by theorem~4.41(ii) $f(l) \meets_{f(a)} f(m)$.

\iind By (1), $f(d) \apart f(a)$,

\iind so $f(d) \out f(m)$, so $f(m) \apart f(n)$,

\iind so, since $f(e) \in f(m),f(n)$, this gives $f(m) \meets f(n)$.

\iind Since $bc \preparallel n$, by theorem~5.9(i) choose a plane $Q:\Pl_1$
such that $Q \perp bc,n$.

\iind Then by part~(iv) $f(Q) \perp f(bc),f(n)$,

\iind so by theorem~4.59(iii) $f(bc) \apart f(m)$,

\iind so, since $f(c) \in f(bc),f(m)$, this gives $f(bc) \meets_{f(c)} f(m)$.

\iind By (1) $f(a) \apart f(c)$,

\iind so since $f(a) \in f(m)$ this implies $f(a) \out f(bc)$,

\iind so $f(a) \apart f(b)$.

\ind This shows that $\forall a,b:\P_1\ (a \apart b \imp f(a) \apart f(b))$.

\ind Thus by theorem~7.16(i) $f$ is a monomorphism.

This shows that if $\iocgeom{_1}$ is Euclidean then $f$ is a monomorphism.

\medbreak

(vii)

Suppose the geometry $\iocgeom{_1}$ is Archimedean.

\ind For any line segment $\seg cd$, let us say that $\seg cd$ is \i{made
positive by f}, $MP(\seg cd)$, iff $f(c) \apart f(d)$.

\ind Consider any points $c_1,d_1,c_2,d_2:\P_2$ such that $MP(\seg{c_1}{d_1})$
and $\seg{c_1}{d_1} \cong \seg{c_2}{d_2}$.

\iind Then $\seg{f(c_1)}{f(d_1)} \cong \seg{f(c_2)}{f(d_2)}$,

\iind so by theorem~4.4(v) $MP(\seg{c_2}{d_2})$.

\ind This shows that $\forall c_1,d_1,c_2,d_2:\P_1\ (MP(\seg{c_1}{d_1}) \and
\seg{c_1}{d_1} \cong \seg{c_2}{d_2} \imp MP(\seg{c_2}{d_2}))$.~(2)

\ind Consider any points $c_1,d_1,c_2,d_2:\P_1$ such that
$MP(\seg{c_1}{d_1}+\seg{c_2}{d_2})$.

\iind Now, $c_1 \apart d_1$ and $c_2 \apart d_2$,

\iind and $\seg{c_1}{d_1}+\seg{c_2}{d_2} \equiv \seg{c_1}e$, where $e$ is the
point such that $\B(c_1,d_1,e)$ and $\seg{c_2}{d_2} \cong \seg{d_1}e$.

\iind Thus $f(c_1) \apart
f(e)$, so $f(c_1) \apart f(d_1) \OR f(d_1) \apart f(e)$.

\iind By (2), $MP(\seg{d_1}e) \imp MP(\seg{c_2}{d_2})$.

\iind So $MP(\seg{c_1}{d_1}) \OR MP(\seg{c_2}{d_2})$.

\ind This shows that $\forall c_1,d_1,c_2,d_2\
(MP(\seg{c_1}{d_1}+\seg{c_2}{d_2}) \imp MP(\seg{c_1}{d_1}) \OR
MP(\seg{c_2}{d_2}))$.~(3)

\ind Consider any points $c,d:\P_1$.

\iind Define an inductive hypothesis $P_n$, for any positive integer $n$, as
$MP(n\cdot\seg cd) \imp MP(\seg cd)$.

\iind Then $P_1$ holds immediately.

\iind Consider any $n:\Z^+$ such that $P_n$ holds.

\iiind Suppose $MP((n+1)\cdot\seg cd)$.

\iiiind Then, by (3), $MP(n\cdot\seg cd) \OR MP(\seg cd)$,

\iiiind so, by $P_n$, $MP(\seg cd)$.

\iiind This shows that $MP((n+1)\cdot\seg cd) \imp MP(\seg cd)$,

\iiind i.e., $P_{n+1}$ holds.

\iind This shows that $\forall n:\Z^+\ (P_n \imp P_{n+1})$.

\iind Hence by induction $\forall n:\Z^+\ P_n$.

\ind This shows that $\forall c,d:\P_1\ \forall n:\Z^+\ (MP(n\cdot\seg cd) \imp
MP(\seg cd))$.~(4)

\ind We have already chosen points $a_0,b_0:\P_1$ such that
$MP(\seg{a_0}{b_0})$ and $a_0 \apart b_0$.

\ind Consider any separate points $c,d:\P_1$.

\iind By the Archimedean axiom~(6.2) choose $n:\Z^+$ such that $n \cdot \seg cd
\longer \seg{a_0}{b_0}$.

\iind By theorem~4.3(iv) choose a point $e:\P_1$ such that $e \sim_{a_0} b_0$
and $\seg{a_0}e \cong n\cdot\seg cd$.

\iind Then since $\seg{a_0}e \cong n\cdot\seg cd \longer \seg{a_0}{b_0}$
theorem~4.3(v) gives $\B(a_0,b_0,e)$.

\iind Since $\B(a_0,b_0,e)$ and $MP(\seg{a_0}{b_0})$, by the definition of an
io-homomorphism $MP(\seg{a_0}e)$.

\iind so by (2) $MP(n\cdot\seg cd)$,

\iind so by (4) $MP(\seg cd)$.

\ind This shows that $\forall c,d:\P_1\ (c \apart d \imp f(c) \apart f(d))$.

\ind Then by theorem~7.16(i) $f$ is a monomorphism.

This shows that if $\iocgeom{_1}$ is Archimedean then $f$ is a monomorphism.

\medbreak

Now for parts~(viii,ix) assume that $f$ is a monomorphism.

(viii)

Consider any points $a,b,c,a',b',c':\P_1$ such that $f(a),f(c) \apart f(b)$ and
$f(a'),f(c') \apart f(b')$.

\ind Then $a,c \apart b$ and $a',c' \apart b$,

\ind so $\angle{f(a)}{f(b)}{f(c)}$, $\angle{f(a')}{f(b')}{f(c')}$, $\angle
abc$, $\angle{a'}{b'}{c'}$ are angles.

\ind Part~(i) gives $\angle{f(a)}{f(b)}{f(c)} \smaller
\angle{f(a')}{f(b')}{f(c')} \imp \angle abc \smaller \angle{a'}{b'}{c'}$.

\ind Conversely suppose $\angle abc \smaller \angle{a'}{b'}{c'}$.

\iind By definition choose points $d,e,d',e':\P_1$ such that $\B(b,d,a)$ and
$\B(b,e,c)$ and $\B(b',d',a')$ and $\B(b',e',c')$ and $\seg bd \cong
\seg{b'}{d'}$ and $\seg be \cong \seg{b'}{e'}$ and $\seg de \shorter
\seg{d'}{e'}$.

\iind Then $\B(f(b),f(d),f(a))$ and $\B(f(b),f(e),f(c))$ and
$\B(f(b'),f(d'),f(a'))$ and $\B(f(b'),f(e'),f(c'))$ and $\seg{f(b)}{f(d)} \cong
\seg{f(b')}{f(d')}$ and $\seg{f(b)}{f(e)} \cong \seg{f(b')}{f(e')}$ and
$\seg{f(d)}{f(e)} \shorter \seg{f(d')}{f(e')}$.

\iind Thus $\angle{f(a)}{f(b)}{f(c)} \smaller \angle{f(a')}{f(b')}{f(c')}$.

\ind This shows that $\angle abc \smaller \angle{a'}{b'}{c'} \imp
\angle{f(a)}{f(b)}{f(c)} \smaller \angle{f(a')}{f(b')}{f(c')}$.

This shows that $\forall a,b,c,a',b',c':\P_1\ (f(a),f(c) \apart f(b) \and
f(a'),f(c') \apart f(b') \imp (\angle{f(a)}{f(b)}{f(c)} \smaller
\angle{f(a')}{f(b')}{f(c')} \iff \angle abc \smaller \angle{a'}{b'}{c'}))$.

\medbreak

(ix)

For any points $a,b,c,d,e$ such that $a \apart b$ and $c \apart d$,
$$\eqalign{
\seg ab + \seg cd \equiv \seg ae 
&\iff \B(a,b,e) \and \seg cd \cong \seg be \cr
&\iff \B(f(a),f(b),f(e)) \and \seg{f(c)}{f(d)} \cong \seg{f(b)}{f(e)} \cr
&\iff \seg{f(a)}{f(b)} + \seg{f(c)}{f(d)} \equiv \seg{f(a)}{f(e)}.
}$$
\qed }

\theorem 7.18. If $f:\iocgeom{_1}\to\iocgeom{_2}$ is a monomorphism of
Euclidean incidence-order-congruence geometries then

\item{(i)} $\forall l,m:\L_1\ (l \preparallel m \iff f(l) \preparallel f(m))$

\item{(ii)} $\forall P,Q:\Pl_1\ (P \preparallel Q \iff f(P) \preparallel
f(Q))$

\item{(iii)} $\forall l,m:\L_1\ (l \parallel m \iff f(l) \parallel f(m))$

\item{(iv)} $\forall P,Q:\Pl_1\ (P \parallel Q \iff f(P) \parallel f(Q))$.

\item{(v)} $\forall l,m:\L_1\ (l \meets m \iff f(l) \meets f(m))$

\item{(vi)} $\forall P:\Pl_1\ \forall l:\L_1\ (P \meets l \iff f(P) \meets
f(l))$

\indentedlayout{

\proof

(i)

Consider any lines $l,m:\L_1$ such that $l \preparallel m$.

\ind By theorem~5.9(i) choose a plane $P:\Pl_1$ such that $P \perp l,m$.

\ind Choose the points $a,b:\P_1$ such that $P \perp_a l$ and $P \perp_b m$.

\ind By theorem~7.16(ii) $f(P) \perp_{f(a)} f(l)$ and $f(P) \perp_{f(b)} f(m)$,

\ind so $f(P) \perp f(l),f(m)$,

\ind so by theorem~5.9(i) $f(l) \preparallel f(m)$.

This shows that $\forall l,m:\L_1\ (l \preparallel m \imp f(l) \preparallel
f(m))$.

Conversely consider any lines $l,m:\L_1$ such that $f(l) \preparallel f(m)$.

\ind Choose a point $a\from m$.

\ind By theorem~4.64(i) choose the plane $P:\Pl_1$ such that $a \in P$ and $P
\perp l$.

\ind By theorem~4.53 choose the line $m':\L_1$ such that $P \perp_a m'$.

\ind Thus by theorem~5.9(i) $l \preparallel m'$,

\ind so, by what has just been proved, $f(l) \preparallel f(m')$.

\ind Also $f(a) \in f(m),f(m')$.

\ind Then by theorem~3.8(i) $f(m)=f(m')$,

\ind so $m=m'$,

\ind so $l \preparallel m$.

This shows that $\forall l,m:\L_1\ (f(l) \preparallel f(m) \imp l \preparallel
m)$.

Thus $\forall l,m:\L_1\ (l \preparallel m \iff f(l) \preparallel f(m))$.

\medbreak

(ii)

Consider any planes $P,Q:\Pl_1$ such that $P \preparallel Q$.

\ind Choose a plane $l:\L_1$ such that $P,Q \perp l$.

\ind Choose the points $a,b:\P_1$ such that $P \perp_a l$ and $Q \perp_b l$.

\ind By theorem~7.16(ii) $f(P) \perp_{f(a)} f(l)$ and $f(Q) \perp_{f(b)} f(l)$,

\ind so $f(P),f(Q) \perp f(l)$,

\ind so by theorem~7.12(i) $f(P) \preparallel f(Q)$.

This shows that $\forall P,Q:\Pl_1\ (P \preparallel Q \imp f(P) \preparallel
f(Q))$.

Conversely consider any planes $P,Q:\Pl_1$ such that $f(P) \preparallel f(Q)$.

\ind Choose a point $a\from Q$.

\ind By theorem~4.63 choose the line $l:\L_1$ such that $a \in l$ and $P
\perp l$.

\ind By theorem~4.50(ii) choose the plane $Q':\Pl_1$ such that $Q' \perp_a l$.

\ind Then by theorem~5.8(i) $P \preparallel Q'$,

\ind so, by what has just been proved, $f(P) \preparallel f(Q')$.

\ind Also $f(a) \in f(Q),f(Q')$.

\ind Then by theorem~3.8(ii) $f(Q)=f(Q')$,

\ind so $Q=Q'$,

\ind so $P \preparallel Q$.

This shows that $\forall P,Q:\Pl_1\ (f(P) \preparallel f(Q) \imp P \preparallel
Q)$.

Thus $\forall P,Q:\Pl_1\ (P \preparallel Q \iff f(P) \preparallel f(Q))$.

\medbreak

(iii,iv) follow from parts~(i,ii) by theorem~3.4(iv) and theorem~3.5(iv).

\medbreak

(v)

Consider any lines $l,m:\L_1$ such that $l \meets m$.

\ind Choose the point $a:\P_1$ such that $l \meets_a m$.

\ind Then $l \apart m$ and $a \in l,m$,

\ind so $f(l) \apart f(m)$ and $f(a) \in f(l),f(m)$,

\ind so $f(l) \meets_{f(a)} f(m)$,

\ind so $f(l) \meets f(m)$.

This shows that $\forall l,m:\L_1\ (l \meets m \imp f(l) \meets f(m))$.

Conversely consider any lines $l,m:\L_1$ such that $f(l) \meets f(m)$.

\ind Choose the point $a':\P_2$ such that $f(l) \meets_{a'} f(m)$.

\ind Then $f(l) \apart f(m)$ and $a' \in f(l),f(m)$,

\ind so $l \apart m$,

\ind so choose a point $b:\P_1$ such that $b \out l$ and $b \in m$.

\ind By axiom~3.1 choose a line $n:\L_1$ such that $b \in n$ and $l \parallel
n$.

\ind Then $f(b) \in f(m),f(n)$,

\ind and by part~(iii) $f(l) \parallel f(n)$,

\ind so $a' \out f(n)$,

\ind so $f(m) \apart f(n)$,

\ind so $m \apart n$,

\ind so $m \meets_b n$,

\ind so by theorem~1.19(iv) choose the plane $P$ such that $m,n \liesin P$.

\ind Then by theorem~7.8(i) $f(m),f(n) \liesin f(P)$.

\ind Since $f(l) \parallel f(n)$ and $f(n) \liesin f(P)$ and $a' \in f(m)
\liesin f(P)$ and $a' \in f(l)$, theorem~2.36(viii) gives $f(l) \liesin f(P)$,

\ind so by theorem~7.8(i) $l \liesin P$.

\ind Then since $l \parallel n \meets m$ theorem~3.2(v) gives $l \meets m$.

This shows that $\forall l,m:\L_1\ (f(l) \meets f(m) \imp l \meets m)$.

\medbreak

(vi)

Consider any plane $P:\Pl_1$ and any line $l:\L_1$ such that $P \meets l$.

\ind Choose the point $a:\P_1$ such that $P \meets_a l$.

\ind Then $l \liesout P$ and $a \in P,l$,

\ind so by theorem~7.8(ii) $f(l) \liesout f(P)$ and $f(a) \in f(P),f(l)$,

\ind so $f(P) \meets_{f(a)} f(l)$,

\ind so $f(P) \meets f(l)$.

This shows that $\forall P:\Pl_1\ \forall l:\L_1\ (P \meets l \imp f(P) \meets
f(l))$.

Conversely consider any plane $P:\Pl_1$ and any line $l:\L_1$ such that $f(P)
\meets f(l)$.

\ind Choose the point $a':\P_2$ such that $f(P) \meets_{a'} f(l)$.

\ind Then $f(l) \liesout f(P)$ and $a' \in f(P),f(l)$,

\ind so by theorem~7.8(ii) $l \liesout P$,

\ind so choose a point $b:\P_1$ such that $b \in l$ and $b \out P$.

\ind By theorem~3.1(i) choose a plane $Q:\Pl_1$ such that $b \in Q$ and $P
\parallel Q$.

\ind Then $f(b) \in f(Q),f(l)$,

\ind and by part~(iv) $f(P) \parallel f(Q)$,

\ind so $a' \out f(Q)$,

\ind so $f(l) \liesout f(Q)$,

\ind so by theorem~7.8(ii) $l \liesout Q$,

\ind so $Q \meets_b l$,

\ind so by theorem~3.2(vii) $P \meets l$.

This shows that $\forall P:\Pl_1\ \forall l:\L_1\ (f(P) \meets f(l) \imp P
\meets l)$. \qed }

\theorem 7.19. If $\G_1\equiv\iocgeom{_1}$ and $\G_2\equiv\iocgeom{_2}$ are
incidence-order-congruence geometries, and $l_1: \L_1$ and $l_2: \L_2$, and
$0_1,1_1$ are separate points on $l_1$ and $0_2,1_2$ are separate points on
$l_2$, and if $f:\G_1\to\G_2$ is an incidence-order-congruence homomorphism with
$f(l_1) = l_2$ and $f(0_1) = 0_2$ and $f(1_1) = 1_2$, then $f|_{points(l_1)}:
\Cal P_{0_1,1_1}(l_1) \to \Cal P_{0_2,1_2}(l_2)$ is an ordered abelian group
(oag) homomorphism.

\indentedlayout{

\proof

Consider any $\G_1,\G_2,l_1,l_2,0_1,1_1,0_2,l_2,f$ as above.

\ind Then $f|_{points(l_1)}$ maps $points(l_1)$ to $points(l_2)$.

\ind Consider any point $a\from l$ such that $f(a) \sim_{0_2} 1_2$.

\iind This means $f(a) \sim_{f(0_1)} f(1_1)$,

\iind so by theorem~7.11(iii) $a \sim_{0_1} 1_1$.

\ind This shows that $\forall a\from l\ (f(a) \sim_{0_2} 1_2 \imp a
\sim_{0_1} 1_1)$.

\ind Since $f$ is an ioc-homomorphism we have
$\forall a,b,c,d:\P_1\ (\seg{f(a)}{f(b)} \shorter \seg{f(c)}{f(d)} \imp \seg ab
\shorter \seg cd)$.

\ind Thus all the conditions of theorem~4.116 hold,

\ind so $f|_{points(l_1)}: \Cal P_{0_1,1_1}(l_1) \to \Cal P_{0_2,1_2}(l_2)$ is
an oag homomorphism. This proves the theorem. \qed }

\theorem 7.20. For any Euclidean incidence-order-congruence geometries
$\G_1 \equiv \iocgeom{_1}$ and $\G_2 \equiv \iocgeom{_2}$, any function
$f:\P_1\to\P_2$ such that

\smallskip

\item{(a)} $f:\P_1\to\P_2$ is positively bijective

\item{(b)}$\forall^\#a,b:\P_1\ \forall c:\P_1\ (c \out ab \iff f(e) \out
f(a)f(b))$

\item{(c)} $\forall a,b,a',b':\P_1\ (\seg ab \shorter \seg{a'}{b'} \iff
\seg{f(a)}{f(b)} \shorter \seg{f(a')}{f(b')})$

\smallskip\f
can be extended uniquely to an ioc-isomorphism $f:\G_1\to\G_2$.

\indentedlayout{

\proof

Consider any Euclidean incidence-order-congruence geometries $\G_1 \equiv
\iocgeom{_1}$ and $\G_2 \equiv \iocgeom{_2}$ and any function $f:\P_1\to\P_2$
satisfying conditions (a--c).

\ind Consider any points $a,b,c:\P_1$.

\iind Then
$$\eqqalign\quad{
\B(a,b,c)
&\iff a \apart c \and b \in ac \and \seg ab, \seg bc \shorter \seg ac
&\text{by theorem~4.6(vi)} \cr
&\iff f(a) \apart f(c) \and f(b) \in f(a)f(c)
&\cr&\phantom{\iff}
\and \seg{f(a)}{f(b)},\, \seg{f(b)}{f(c)} \shorter \seg{f(a)}{f(c)}
&\text{by conditions~(a--c)} \cr
&\iff \B(f(a),f(b),f(c)) &\text{by theorem~4.6(vi).} \cr
}$$

\ind This shows that $\forall a,b,c:\P_1\ (\B(a,b,c) \iff
\B(f(a),f(b),f(c)))$.~(1)

\medbreak

\ind Consider any points $a,b,c:\P_1$.

\iind Then $a,b,c$ are contralinear iff $a \apart b$ and $c \out ab$

\iind iff $f(a) \apart f(b)$ and $f(c) \out f(a)f(b)$ (by conditions~(a,b))

\iind iff $f(a),f(b),f(c)$ are contralinear.

\ind This shows that $\forall a,b,c:\P_1\ (a,b,c \cl \iff f(a),f(b),f(c)
\newline \cl)$.~(2).

\medbreak

\ind Consider any contralinear points $a,b,c:\P$.

\iind Then $f(a),f(b),f(c)$ are contralinear.

\iind Choose a point $e$ such that $e \out abc$.

\iind By theorem~4.80(iii) choose the point $e^*$ such that $R_0(e,abc,e^*)$,

\iind i.e., $e \apart e^*$ and $abc$ is the mediator of $e$ and $e^*$,

\iind so $\seg ae \cong \seg a{e^*}$ and $\seg be \cong \seg b{e^*}$ and
$\seg ce \cong \seg c{e^*}$.

\iind Then by condition~(a) $f(e) \apart f(e^*)$,

\iind and by condition~(c) $\seg{f(a)}{f(e)} \cong \seg{f(a)}{f(e^*)}$ and
$\seg{f(b)}{f(e)} \cong \seg{f(b)}{f(e^*)}$ and $\seg{f(c)}{f(e)} \cong
\seg{f(c)}{f(e^*)}$,

\iind so by theorem~4.46(ii) the plane $f(a)f(b)f(c)$ is the mediator of $f(e)$
and $f(e^*)$.

\iind Then, by theorem~4.47(v) and condition~(c),

\iind $\forall d:\P\ (d \out abc \iff \seg de \incong \seg d{e^*}
\iff \seg{f(d)}{f(e)} \incong \seg{f(d)}{f(e^*)}
\iff f(d) \out f(a)f(b)f(c))$.

\ind This shows that $\forall^\text{cl}a,b,c:\P_1\ \forall d:\P_1\ (d \out abc
\iff f(d) \out f(a)f(b)f(c))$.~(3)

\medbreak

\ind Consider any points $a,b,c,d:\P_1$.

\iind Then $a,b,c,d$ are contraplanar iff $a,b,c$ are contralinear and $d \out
abc$

\iind iff $f(a),f(b),f(c)$ are contralinear and $f(d) \out f(a)f(b)f(c)$ (by
(2) and (3))

\iind iff $f(a),f(b),f(c),f(d)$ are contraplanar.

\ind This shows that $\forall a,b,c,d:\P_1\ (a,b,c,d \cp \iff
f(a),f(b),f(c),f(d) \cp)$.~(4)

\medbreak

\ind Then by theorem~7.10 $f$ can be extended uniquely to an i-isomorphism
$f:\G_1\to\G_2$.

\ind By (1) and theorem~7.4 $f$ is an io-isomorphism,

\ind and by condition~(c) and theorem~7.6 $f$ is an ioc-isomorphism.

This proves the theorem. \qed }

\subhead{7.3. Subgeometries}

\defn An incidence-order-congruence geometry, $\G_1\equiv\iocgeom{_1}$, is a
\i{subgeometry} of another one, $\G_2\equiv\iocgeom{_2}$, iff $\P_1 \subseteq
\P_2$ and $\L_1 \subseteq \L_2$ and $\Pl_1 \subseteq \Pl_2$ and
$\out_1,\B_1,\shorter_1$ are the restrictions of $\out_2,\B_2,\shorter_2$ to
$\G_1$.

\theorem 7.21. If $\G_1$ is a subgeometry of $\G_2$ then the inclusion
function $i:\G_1\to\G_2$ is an ioc-monomorphism.

\indentedlayout{

\proof This is immediate. \qed }

\defn If $f:\G_1\to\G_2$ is a homomorphism of incidence-order-congruence
geometries $\G_1\equiv\iocgeom{_1}$ and $\G_2\equiv\iocgeom{_2}$ then the
\i{image} $f(\G_1)$ is $(f(\P_1),f(\L_1),f(\Pl_1),\out',\B',\shorter')$, where
$$\eqalign{
&\forall a':\P_2\ \forall l':\L_2\ (a' \out' l' \iff \exists a:\P_1\ \exists
l:\L_1\ (f(a)=a' \and f(l)=l' \and a \out_1 l)) \cr
&\forall a':\P_2\ \forall P':\Pl_2\ (a' \out' P' \iff \exists a:\P_1\ \exists
P:\Pl_1\ (f(a)=a' \and f(P)=P' \and a \out_1 P)) \cr
&\forall a',b',c':\P_2\ \lround \B'(a',b',c') \iff
\exists a,b,c:\P_1\ \lround f(a)=a' \and f(b)=b' \and f(c)=c' \and
\cr&\phantom{\forall a',b',c':\P_2\ \lround \B'(a',b',c') \iff \exists
a,b,c:\P_1\
\lround}
\B_1(a,b,c) \rround\rround \cr
&\forall a',b',c',d':\P_2\ \lround \seg{a'}{b'} \shorter' \seg{c'}{d'} \iff
\exists
a,b,c,d:\P_1\ \lround f(a)=a' \and f(b)=b' \and f(c)=c' \and
\cr&\phantom{\forall a',b',c',d':\P_2\ \lround \seg{a'}{b'} \shorter'
\seg{c'}{d'} \iff \exists
a,b,c,d:\P_1\ \lround}
f(d)=d' \and \seg ab \shorter_1 \seg cd \rround\rround.
}$$

\theorem 7.22. If $f:\G_1\to\G_2$ is an ioc-monomorphism then $f(\G_1)$ is an
ioc-geometry and a subgeometry of $\G_2$.

\indentedlayout{

\proof

Consider any ioc-monomorphism $f:\G_1\to\G_2$.

\ind Then $f(\G_1)$ is isomorphic to $\G_1$ and so satisfies the axioms for an
ioc-geometry.

\ind It follows also that $\out',\B',\shorter'$ are the restrictions of
$\out_2,\B_2,\shorter_2$ to $f(\P_1),f(\L_1),f(\Pl_1)$, so $f(\G_1)$ is a
subgeometry of $\G_2$.

This proves the theorem. \qed }

\medskip\f
Similar definitions and theorems apply to incidence-order geometries and
incidence geometries.

\subhead{7.4. Monomorphisms and isomorphisms from a geometry to a triple model}

\theorem 7.23. For any Euclidean incidence-order geometry $\G$, giving an
ordered division algebra $\DVR$, and a triple model $\IOG(\DVR)$, and for any
coordinate frame $(a,b_1,b_2,b_3)$ for $\G$, there exists an isomorphism
$f:\G\to\IOG(\DVR)$ that, restricted to points, equals the coordinate function
for $(a,b_1,b_2,b_3)$.

\indentedlayout{

\proof

Consider any Euclidean incidence-order geometry $\G\equiv\iogeom{}$ and any
coordinate frame $(a,b_1,b_2,b_3)$ for $\G$.

\ind Construct the ordered division algebra $\DVR$ from $\G$ and the
triple model $\IOCG(\DVR) \equiv \iocgeom{_0}$.

\ind Define the coordinate function $f:\P\to DVR^3$ for the frame
$(a,b_1,b_2,b_3)$, as in \S3.8.

\ind By theorem~3.66(i) $f$ is a positive bijection, and so surjective.

\ind For any points $a^*,b^*,c^*,d^*\in\P$,
$$\eqqalign\quad{
&a^*,b^*,c^*,d^* \cp &\cr
&\iff (f(b^*)-f(a^*),f(c^*)-f(a^*),f(d^*)-f(a^*)) \spans
&\text{by theorem~3.70} \cr
&\iff f(a^*),f(b^*),f(c^*),f(d^*) \cp
&\text{by theorem~1.23(ii).} \cr
}$$

\ind Thus by theorem~7.10 $f:\P\to DVR^3$ can be extended to an i-isomorphism
$f:\igeom{}\to\IG(\DVR)$.

\ind Moreover by theorem~3.68(ii) $\forall c,d,e\ (\B(c,d,e) \iff
\B_0(f(c),f(d),f(e)))$.

\ind Hence $f:\G\to\IOG(\DVR)$ is an io-isomorphism.

This proves the theorem. \qed }

\theorem 7.24. For any Euclidean incidence-order-congruence geometry $\G$,
giving an ordered field $\DVR$ and a triple model $\IOCG(\DVR)$, and for
any orthonormal coordinate frame $(a,b_1,b_2,b_3)$ for $\G$, there exists an
isomorphism $f:\G\to\IOCG(\DVR)$ that, restricted to points, equals the
coordinate function for $(a,b_1,b_2,b_3)$.

\indentedlayout{

\proof

Consider any Euclidean incidence-order-congruence geometry $\G\equiv\iocgeom{}$
and any orthonormal coordinate frame $(a,b_1,b_2,b_3)$ for $\G$.

\ind Construct the ordered field $\DVR$ from $\G$ and the triple model
$\IOCG(\DVR) \equiv \iocgeom{_0}$.

\ind By theorem~7.23 construct an incidence-order isomorphism $f:\iogeom{} \to
\IOG(\DVR)$ that, restricted to points, equals the coordinate function for
$(a,b_1,b_2,b_3)$.

\ind To show that $f$ is an incidence-order-congruence isomorphism it is
simply necessary to show $\forall c,d,c',d':\P\ (\seg cd \shorter \seg{c'}{d'}
\iff \seg{f(c)}{f(d)} \shorter_0 \seg{f(c')}{f(d')})$.

\ind Define the inner product for vectors in $\G$, relative to the unit line
segment $\seg a{b_1}$ (see \S5.9).

\ind Consider any points $c,d,c',d':\P$.

\iind For each $i:\{1,2,3\}$, define the projections $c_i \equiv \pi_{l_i}(c)$,
$d_i \equiv \pi_{l_i}(d)$, $c'_i \equiv \pi_{l_i}(c')$, $d'_i \equiv
\pi_{l_i}(d)$ of $c,d,c',d'$ onto the coordinate axis $l_i$.

\iind Then
$$\hskip-7pt\eqqalign\ {
\seg cd \shorter \seg{c'}{d'}
&\iff \vec cd \cdot \vec cd < \vec{c'}{d'} \cdot \vec{c'}{d'}
&\text{by theorem~5.56}\cr
&\iff \textstyle \sum_{i=1}^3 (f_i(d_i)-f_i(c_i))^2 <
\sum_{i=1}^3 (f_i(d'_i)-f_i(c'_i))^2
&\text{by theorem~5.58(i)}\cr
&\iff \norm{f(d)-f(c)}^2 < \norm{f(d')-f(c')}^2
&\text{by definition of $f$}\cr
&\iff \seg{f(c)}{f(d)} \shorter_0 \seg{f(c')}{f(d')}
&\text{by definition of $\shorter_0$.}\cr
}$$

\ind This shows that $\forall c,d,c',d':\P\ (\seg cd \shorter \seg{c'}{d'} \iff
\seg{f(c)}{f(d)} \shorter_0 \seg{f(c')}{f(d')})$.

\ind Thus $f:\G\to\IOCG(\DVR)$ is an ioc-isomorphism.

This proves the theorem. \qed }

\theorem 7.25. For any incidence-order-congruence geometry $\G$, any
orthonormal coordinate frame $(a,b_1,\allowbreak b_2, b_3)$ for it, and any
Archimedean and Pythagorean ordered field $\Cal R$, there exists
\i{at most one} monomorphism $f:\G\to\IOCG(\Cal R)$ such that $f(a) = (0,0,0)$
and $f(b_1) = (1,0,0)$ and $f(b_2) = (0,1,0)$ and $f(b_3) = (0,0,1)$.

\indentedlayout{

\proof

Consider any incidence-order-congruence geometry $\G \equiv \iocgeom{}$, any
orthonormal coordinate frame $(a,b_1,b_2,b_3)$ for it, and any Archimedean
and Pythagorean ordered field $\Cal R \equiv \orf{}$.

\ind In $\IOCG(\Cal R)$ choose points $a' \equiv (0,0,0)$ and $b'_1 \equiv
(1,0,0)$ and $b'_2 \equiv (0,1,0)$ and $b'_3 \equiv (0,0,1)$, and lines $l'_1
\equiv a'b'_1$ and $l'_2 \equiv a'b'_2$ and $l'_3 \equiv a'b'_3$.

\ind By theorem~4.143 $(a',b'_1,b'_2,b'_3)$ is an orthonormal coordinate frame
for $\IOCG(\Cal R)$.

\ind Consider any monomorphisms $f,g:\G\to\IOCG(\Cal R)$ such that $f(a),g(a) =
a'$ and $f(b_1),g(b_1) = b'_1$ and $f(b_2),g(b_2) = b'_2$ and $f(b_3),g(b_3) =
b'_3$.

\iind Define the coordinate axes $l_1\equiv ab_1$ and
$l_2\equiv ab_2$ and $l_3\equiv ab_3$.

\iind Then $f(l_1) = l'_1$ and $f(l_2) = l'_2$ and $f(l_3) = l'_3$.

\iind By theorem~7.19 $f|_{points(l_1)}:\Cal P_{a,b_1}(l_1) \to \Cal
P_{a',b'_1}(l_1')$ and $f|_{points(l_2)}:\Cal P_{a,b_2}(l_2) \to \Cal
P_{a',b'_2}(l_2')$ and $f|_{points(l_3)}:\Cal P_{a,b_3}(l_3) \to \Cal
P_{a',b'_3}(l_3')$ are ordered abelian group (oag) homomorphisms.

\iind Theorem~5.83 provides oag isomorphisms $i_1: \Cal R \to \Cal
P_{a'b'_1}(l'_1)$ and $i_2: \Cal R \to \Cal P_{a',b'_2}(l'_2)$ and $i_3: \Cal R
\to \Cal P_{a',b_3'}(l'_3)$.

\iind Then $i_1\inv \circ f|_{points(l_1)}:\Cal P_{a,b_1}(l_1) \to \Cal R$ and
$i_2\inv \circ f|_{points(l_2)}:\Cal P_{a,b_2}(l_2) \to \Cal R$ and $i_3\inv
\circ f|_{points(l_3)}:\Cal P_{a,b_3}(l_3) \to \Cal R$ are oag homomorphisms.

\iind Similarly $i_1\inv \circ g|_{points(l_1)}:\Cal P_{a,b_1}(l_1) \to \Cal R$
and $i_2\inv \circ g|_{points(l_2)}:\Cal P_{a,b_2}(l_2) \to \Cal R$ and $i_3\inv
\circ g|_{points(l_3)}:\Cal P_{a,b_3}(l_3) \to \Cal R$ are oag homomorphisms.

\iind Moreover $(i_1\inv \circ f|_{points(l_1)})(b_1) = i_1\inv(b'_1) =
(i_1\inv \circ g|_{points(l_1)})(b_1)$, and similarly $(i_2\inv \circ
f|_{points(l_2)})(b_2) = (i_2\inv \circ g|_{points(l_2)})(b_2)$ and $(i_3\inv
\circ f|_{points(l_3)})(b_3) = (i_3\inv \circ g|_{points(l_3)})(b_3)$.

\iind Since $\Cal R$ is Archimedean, theorem~0.19 gives
$i_1\inv \circ f|_{points(l_1)} = i_1\inv \circ g|_{points(l_1)}$ and $i_2\inv
\circ f|_{points(l_2)} = i_2\inv \circ g|_{points(l_2)}$ and $i_3\inv \circ
f|_{points(l_3)} = i_3\inv \circ g|_{points(l_3)}$,

\iind so $f|_{points(l_1)} = g|_{points(l_1)}$ and $f|_{points(l_2)} =
g|_{points(l_2)}$ and $f|_{points(l_3)} = g|_{points(l_3)}$.

\iind Consider any point $c:\P$.

\iiind We have $f(a) \apart f(b_1)$ and $g(a) \apart g(b_1)$,

\iiind so by theorem~7.17(v) $\pi_{l'_1}(f(c)) = f(\pi_{l_1}(c))
= g(\pi_{l_1}(c)) = \pi_{l'_1}(g(c))$,

\iiind and similarly $\pi_{l'_2}(f(c)) = \pi_{l'_2}(g(c))$ and
$\pi_{l'_3}(f(c)) = \pi_{l'_3}(g(c))$,

\iiind so by theorem~4.79 $f(c) = g(c)$.

\iind This shows that $\forall c:\P\ f(c) = g(c)$.

\iind Consider any line $l:\L$.

\iiind Choose separate points $c,d\from l$.

\iiind Then $f(c)=g(c)$ and $f(d)=g(d)$ and $f(c),f(d) \in f(l),g(l)$ and $f(c)
\apart f(d)$,

\iiind so by theorem~1.2(i) $f(l) = g(l)$.

\iind This shows that $\forall l:\L\ f(l) = g(l)$.

\iind Consider any plane $P:\Pl$.

\iiind Choose contralinear points $c,d,e \from P$.

\iiind Now, $f(c)=g(c)$ and $f(d)=g(d)$ and $f(e)=g(e)$,

\iiind so $f(c),f(d),f(e) \in f(P),g(P)$,

\iiind and by theorem~7.7(iv) $f(c),f(d),f(e)$ are contralinear,

\iiind so by theorem~1.7(i) $f(P) = g(P)$.

\iind This shows that $\forall P:\Pl\ f(P) = g(P)$.

\iind Thus $f=g$.

\ind This shows that there is at most one monomorphism $f:\G\to\IOCG(\Cal
R)$ such that $f(a)=a'$ and $f(b_1)=b'_1$ and $f(b_2)=b'_2$ and $f(b_3)=b'_3$.

This proves the theorem. \qed }

\theorem 7.26. For any Euclidean and Archimedean incidence-order-congruence
geometry $\G$, giving an ordered field $\DVR$, and any orthonormal
coordinate frame $(a,b_1,\allowbreak b_2,b_3)$ for $\G$, there exists a unique
monomorphism $f:\G\to\IOCG(\DVR)$ such that $f(a)=(0,0,0)$ and $f(b_1)=(1,0,0)$
and $f(b_2)=(0,1,0)$ and $f(b_3)=(0,0,1)$; moreover, $f$ is an isomorphism.

\indentedlayout{

\proof

Consider any Euclidean and Archimedean incidence-order-congruence geometry $\G$
and any orthonormal coordinate frame $(a,b_1,b_2,b_3)$ for it.

\ind Construct the ordered field $\DVR$ of directed vector ratios and the
triple model $\IOCG(\DVR)$.

\ind Since $\G$ is Euclidean and Archimedean, theorem~6.2 tells us that $\DVR$
is also Archimedean.

\ind By theorem~5.59 $\DVR$ is Pythagorean.

\ind Theorem~7.24 tells us that there is an ioc-isomorphism $f:\G\to\IOCG(\DVR)$
that, restricted to points, equals the coordinate function for
$(a,b_1,b_2,b_3)$.

\ind By theorem~3.66(ii) $f(a)=(0,0,0)$ and $f(b_1)=(1,0,0)$ and
$f(b_2)=(0,1,0)$ and $f(b_3)=(0,0,1)$.

\ind Theorem~7.25 tells us that there is at most one monomorphism that does
this.

\ind Thus $f$ is the unique such monomorphism, and it is an isomorphism.

This proves the theorem. \qed }

\subhead{7.5. Induced monomorphisms between ordered fields and between geometries}

\defn If $f:\Cal R_1\to\Cal R_2$ is a monomorphism of Pythagorean substantial 
ordered fields then define a monomorphism $f^*:\IOCG(\Cal R_1) \to
\IOCG(\Cal R_2)$ by
$$\eqalign{
\forall a:\P_1\ f^*(a) &\equiv (f(a_1),f(a_2),f(a_3)) \cr
\forall(a,b):\L_1\ f^*((a,b)) &\equiv (f^*(a),f^*(b)) \cr
\forall P:\Pl_1\ f^*(P) &\equiv (f(P_1),f(P_2),f(P_3),f(P_4))
}$$
where $\IOCG(\Cal R_1) \equiv \iocgeom{_1}$ and $\IOCG(\Cal R_2) \equiv
\iocgeom{_2}$.

\theorem 7.27. For any Pythagorean substantial ordered
fields $\Cal R_1$ and $\Cal R_2$, and any monomorphism $f:\Cal R_1\to\Cal R_2$,
$f^*:\IOCG(\Cal R_1)\to\IOCG(\Cal R_2)$ is a monomorphism, as claimed.

\indentedlayout{

\proof

Consider any monomorphism $f:\Cal R_1\to\Cal R_2$ of Pythagorean substantial
ordered fields $\Cal R_1$ and $\Cal R_2$.

\ind We have $\IOCG(\Cal R_1) \equiv \iocgeom{_1}$ and $\IOCG(\Cal R_2) \equiv
\iocgeom{_2}$,
where $\Cal R_1 \equiv \orf{_1}$ and $\Cal R_2 \equiv \orf{_2}$. (I shall drop
subscripts on the relation symbols and the components of $\Cal R_1$ and $\Cal
R_2$).

\ind For any points $a,b:\P_1$,
$$\eqalign{
f^*(a) \apart f^*(b)
&\iff f(a_1) \apart f(b_1) \OR f(a_2) \apart f(b_2) \OR f(a_3) \apart f(b_3)
\cr
&\iff a_1 \apart b_1 \OR a_2 \apart b_2 \OR a_3 \apart b_3 \cr
&\iff a \apart b.
}$$

\ind For any points $a,b:\P_1$, $f^*(a-b) = f^*(a)-f^*(b)$.

\ind For any points $a,b:\P_1$, (with indices $i,j$ ranging over $\{1,\ldots
3\}$)
$$\eqqalign\quad{
f^*(a) \propapart f^*(b)
&\iff \exists i,j\ f(a_i)f(b_j) \apart f(a_j)f(b_i)
&\text{by theorem~0.46(i)}\cr
&\iff \exists i,j\ f(a_i b_j) \apart f(a_j b_i) &\cr
&\iff \exists i,j\ a_i b_j \apart a_j b_i &\cr
&\iff a \propapart b &\text{by theorem~0.46(i).}\cr
}$$

\ind For any points $a,b:\P_1$,
$$ f^*(a) \cdot f^*(b)
= f(a_1)f(b_1) + f(a_2)f(b_2) + f(a_3)f(b_3) = f(a_1b_1+a_2b_2+a_3b_3) = f(a
\cdot b). $$

\ind Hence, for any points $a,b:\P_1$,
$$\eqqalign\quad{
f^*(a) \isosense f^*(b)
&\iff f^*(a) \propto f^*(b) \and f^*(a) \cdot f^*(b) > 0 
&\text{by theorem~0.48(xi)} \cr
&\iff a \propto b \and f(a \cdot b) > 0 & \cr
&\iff a \propto b \and a \cdot b > 0 & \cr
&\iff a \isosense b &\text{by theorem~0.48(xi).} \cr
}$$

\ind Also $\forall a:\P_1\ \norm{f^*(a)}^2 = f(a_1)^2 + f(a_2)^2 + f(a_3)^2
= f(a_1^2+a_2^2+a_3^2) = f(\norm a^2)$.

\ind Now, $f^*$ maps $\P_1$ into $\P_2$.

\ind Consider any line $l \equiv (a,b):\L_1$.

\iind Thus $a \apart b$,

\iind so $f^*(a) \apart f^*(b)$,

\iind so $f^*(l) \equiv (f^*(a),f^*(b)):\L_2$.

\ind This shows that $f^*(\L_1) \subseteq \L_2$.

\ind Consider any plane $P:\Pl_1$.

\iind Then $P_1 \apart 0 \OR P_2 \apart 0 \OR P_3 \apart 0$,

\iind so $f(P_1) \apart 0 \OR f(P_2) \apart 0 \OR f(P_3) \apart 0$,

\iind so $f^*(P) \equiv (f(P_1),f(P_2),f(P_3),f(P_4)) : \Pl_2$.

\ind This shows that $f^*(\Pl_1) \subseteq \Pl_2$.

\ind For any point $a:\P_1$ and line $l \equiv (b,c):\L_1$,
$$\eqalign{
f^*(a) \out f^*(l)
&\iff f^*(a)-f^*(b) \propapart f^*(c)-f^*(b) \cr
&\iff f^*(a-b) \propapart f^*(c-b) \cr
&\iff a-b \propapart c-b \cr
&\iff a \out l.
}$$

\ind For any point $a:\P_1$ and plane $P:\Pl_1$,
$$\eqalign{
f^*(a) \out f^*(P)
&\iff f(a_1)f(P_1) + f(a_2)f(P_2) + f(a_3)f(P_3) \apart f(P_4) \cr
&\iff f(a_1P_1 + a_2P_2 + a_3P_3) \apart f(P_4) \cr
&\iff a_1P_1 + a_2P_2 + a_3P_3 \apart P_4 \cr
&\iff a \out P.
}$$

\ind For any points $a,b,c:\P_1$,
$$\eqalign{
\B(f^*(a),f^*(b),f^*(c))
&\iff f^*(a)-f^*(b) \isosense f^*(b)-f^*(c) \cr
&\iff f^*(a-b) \isosense f^*(b-c) \cr
&\iff a-b \isosense b-c \cr
&\iff \B(a,b,c).
\cr
}$$

\ind For any points $a,b,c,d:\P_1$,
$$\eqalign{
\seg{f^*(a)}{f^*(b)} \shorter \seg{f^*(c)}{f^*(d)}
&\iff \norm{f^*(b)-f^*(a)}^2 < \norm{f^*(d)-f^*(c)}^2 \cr
&\iff \norm{f^*(b-a)}^2 < \norm{f^*(d-c)}^2 \cr
&\iff f(\norm{b-a}^2) < f(\norm{d-c}^2) \cr
&\iff \norm{b-a}^2 < \norm{d-c}^2 \cr
&\iff \seg ab \shorter \seg cd.
}$$

\ind This establishes that $f^*:\IOCG(\Cal R_1)\to\IOCG(\Cal R_2)$ is a
monomorphism.

This proves the theorem. \qed }

\theorem 7.28.

\item{(i)} For any Pythagorean substantial ordered field $\Cal R$, $(id_{\Cal
R})^* = id_{\IOCG(\Cal R)}$.

\item{(ii)} For any Pythagorean substantial ordered fields
$\Cal R_1,\Cal R_2,\allowbreak\Cal R_3$ and any monomorphisms $f:\Cal R_2\to\Cal
R_3$ and $g:\Cal R_1\to\Cal R_2$, $(f \circ g)^* = f^* \circ g^*$.

\item{(iii)} For any Pythagorean substantial ordered fields
$\Cal R_1,\Cal R_2$ and any monomorphism $f:\Cal R_1\to\Cal R_2$, $f^*$ is an
isomorphism iff $f$ is, and in that case $(f\inv)^* = (f^*)\inv$.

\indentedlayout{

\proof

(i,ii) are immediate.

\medbreak

(iii)

Consider any Pythagorean substantial ordered fields $\Cal
R_1,\Cal R_2$ and any monomorphism $f:\Cal R_1\to\Cal R_2$.

\ind Suppose $f:\Cal R_1\to\Cal R_2$ is an isomorphism.

\iind Then $f\inv$ is a monomorphism,

\iind so by theorem~7.27 $f^*:\IOCG(\Cal R_1)\to\IOCG(\Cal R_2)$ and
$(f\inv)^*:\IOCG(\Cal R_2)\to\IOCG(\Cal R_1)$ are monomorphisms,

\iind and by parts~(i,ii) $f^* \circ (f\inv)^* = (f \circ f\inv)^* =
(id_{\R_2})^* = id_{\IOCG(\Cal R_2)}$,

\iind and $(f\inv)^* \circ f^* = (f\inv \circ f)^*
= (id_{\R_1})^* = id_{\IOCG(\Cal R_1)}$,

\iind so $f^*$ is an isomorphism, with $(f\inv)^* = (f^*)\inv$.

\ind This shows that if $f$ is an isomorphism then so is $f^*$, with $(f\inv)^*
= (f^*)\inv$.

\ind Conversely suppose $f^*$ is an isomorphism.

\iind Consider any $y:\R_2$.

\iiind Then $(y,0,0):\P_2$,

\iiind so choose a point $a \equiv (f^*)\inv(y,0,0)$ in $\P_1$.

\iiind Then $f(a_1) = y$,

\iiind so $\exists x:\R_1\ f(x) = y$.

\iind This shows that $\forall y:\R_2\ \exists x:\R_1\ f(x) = y$,

\iind i.e., $f$ is surjective, and hence an isomorphism.

\ind This shows that if $f^*$ is an isomorphism then so is $f$.

This proves part~(iii). \qed }

\theorem 7.29. For any Pythagorean substantial ordered fields $\Cal R_1$ and
$\Cal R_2$, and any monomorphism $f:\Cal R_1\to\Cal R_2$, and any line $l$ in
$\IOCG(\Cal R_1)$ and separate points $a,b\from l$, then 
$$ f^* \circ i_1 = i_2 \circ f $$
where $i_1:\Cal R_1\to\Cal P_{a,b}(l)$ and $i_2:\Cal R_2\to\Cal
P_{f^*(a),f^*(b)}(f^*(l))$ are the ordered abelian group isomorphisms given by
theorem~5.83.

\indentedlayout{

\proof

Consider any such $\Cal R_1,\Cal R_2,f,l,a,b$, where $\Cal R_1 \equiv \orf{_1}$.

\ind Define $a' \equiv f^*(a) \equiv (f(a_1),f(a_2),f(a_3))$ and
$b' \equiv f^*(b) \equiv (f(b_1),f(b_2),f(b_3))$.

\ind For any $x\from\R_1$,
$$\eqalign{
f^*(i_1(x))
&\equiv f^*(a+x(b-a)) \cr
&\equiv f^*((a_1+x(b_1-a_1),\, a_2+x(b_2-a_2),\, a_3+x(b_3-a_3))) \cr
&\equiv (f(a_1+x(b_1-a_1)),\, f(a_2+x(b_2-a_2)),\, f(a_3+x(b_3-a_3))) \cr
&= (f(a_1)+f(x)(f(b_1)-f(a_1)),\ f(a_2)+f(x)(f(b_2)-f(a_2)),\
\cr&\hskip17pt
f(a_3)+f(x)(f(b_3)-f(a_3))) \cr
&\equiv (a'_1+f(x)(b'_1-a'_1),\ a'_2+f(x)(b'_2-a'_2),\
a'_3+f(x)(b'_3-a'_3)) \cr
&\equiv a'+f(x)(b'-a')
\equiv i_2(f(x)). \cr
}$$

\ind Thus $f^* \circ i_1 = i_2 \circ f$.

This proves the theorem. \qed }

\defn For any monomorphism $f:\G_1\to\G_2$ of Euclidean
incidence-order-congruence geometries, where $\G_1\equiv\iocgeom{_1}$ and
$\G_2\equiv\iocgeom{_2}$, define a function $f_*$ from line segments of $\G_1$
to line segments of $\G_2$ by
$$ \forall a,b:\P_1\ f_*(\seg ab) \equiv \seg{f(a)}{f(b)}.$$
Also define a function $f_*$ from vectors of $\G_1$ to vectors of $\G_2$ by
$$ \forall a,b:\P_1\ f_*(\vec ab) \equiv \vec{f(a)}{f(b)}. $$
Define a function $f_*:VR_1\to VR_2$ between their respective vector ratio sets
by
$$ \forall(\u,\v): VR_1\ f_*(\u,\v) \equiv (f_*(\u),f_*(\u)), $$
and define a function $f_*:DVR_1\to DVR_2$ between their respective directed
vector ratio sets by
$$ \forall(U,V): DVR_1\ f_*(U,V) \equiv (f_*(U),f_*(V)). $$

\theorem 7.30. If $f:\G_1\to\G_2$ is a monomorphism of Euclidean
incidence-order-congruence geometries then

\item{(i)} $\forall A,B\ (f_*(A) \shorter_2 f_*(B) \iff A \shorter_1 B)$

\item{(ii)} $\forall A,B\ f_*(A+B) \equiv f_*(A) + f_*(B)$

\medskip\f
where the variables $A,B$ range over positive line segments in $\G_1$.

\indentedlayout{

\proof

(i) is given by theorem~7.5.

\medbreak

(ii)

Consider any positive line segments $A \equiv \seg ab$ and $B \equiv \seg cd$ in
$\G_1$.

\ind Choose the point $e$ such that $\B_1(a,b,e)$ and $\seg cd \cong_1 \seg
be$.

\ind Then $A + B \equiv \seg ae$,

\ind and $\B_2(f(a),f(b),f(e))$ and $\seg{f(c)}{f(d)} \cong_2 \seg{f(b)}{f(e)}$,

\ind so $f_*(A)+f_*(B) \equiv \seg{f(a)}{f(b)}+\seg{f(c)}{f(d)} \equiv
\seg{f(a)}{f(e)} \equiv f_*(A+B)$.

This shows that $\forall A,B\ f_*(A+B) \equiv f_*(A) + f_*(B)$. \qed }

\theorem 7.31. If $f:\G_1\to\G_2$ is a monomorphism of Euclidean
incidence-order-congruence geometries then

\item{(i)} $\forall\u,\v\ (\u = \v \iff f_*(\u) = f_*(\v))$

\item{(ii)} $\forall\u,\v\ (\u \apart \v \iff f_*(\u) \apart f_*(\v))$

\item{(iii)} $\forall\u,\v\ f_*(\u+\v) \equiv f_*(\u)+f_*(\v)$

\item{(iv)} $\forall\u\ f_*(-\u) \equiv -f_*(\u)$

\item{(v)} $\forall \u\ \forall n:\Z\ f_*(n\u) \equiv nf_*(\u)$

\item{(vi)} $\forall\u,\v\ (\u \isosense \v \iff f_*(\u) \isosense f_*(\v))$

\item{(vii)} $\forall\u,\v\ (\u \propapart \v \iff f_*(\u) \propapart f_*(\v))$

\item{(viii)} $\forall\u,\v\ (\u \propto \v \iff f_*(\u) \propto f_*(\v))$

\item{(ix)} $\forall\v\ \mod{f_*(\v)} \equiv f_*(\mod\v)$

\smallskip\f
where the variables $\u,\v$ range over vectors of $\G_1$. (Recall that
$\mod{\vec ab} \equiv \seg ab$.)

\indentedlayout{

\proof

Consider any monomorphism $f:\G_1\to\G_2$ of Euclidean
incidence-order-congruence geometries.

\ind (i)

\ind From theorem~7.18(iii) $\forall\u,\v\ (\u =_1 \v \iff f_*(\u) =_1
f_*(\v))$.

\ind Consider any vectors $\u\equiv\vec ab$ and $\v\equiv\vec cd$ such that $\u
=_2 \v$.

\iind Choose points $e,e'$ of $\G_1$ such that $\vec ab =_1 \vec e{e'}$ and
$\vec e{e'} =_1 \vec cd$.

\iind Then $\vec{f(a)}{f(b)} =_1 \vec{f(e)}{f(e')}$ and $\vec{f(e)}{f(e')} =_1
\vec{f(c)}{f(d)}$,

\iind so $f_*(\u) \equiv \vec{f(a)}{f(b)} =_2 \vec{f(c)}{f(d)} \equiv f_*(\v)$.

\ind This shows that $\forall\u,\v\ (\u =_2 \v \imp f_*(\u) =_2 f_*(\v))$.

\ind Consider any vectors $\u\equiv\vec ab$ and $\v\equiv\vec cd$ such that $\u
= \v$.

\iind Choose points $e,e'$ of $\G_1$ such that $\vec ae =_2 \vec c{e'}$ and
$\vec eb =_2 \vec{e'}d$.

\iind Then $\vec{f(a)}{f(e)} =_2 \vec{f(c)}{f(e')}$ and $\vec{f(e)}{f(b)} =_2
\vec{f(e')}{f(d)}$,

\iind so $f_*(\u) \equiv \vec{f(a)}{f(b)} = \vec{f(c)}{f(d)} \equiv f_*(\v)$.

\ind This shows that $\forall\u,\v\ (\u = \v \imp f_*(\u) = f_*(\v))$.

\ind Conversely consider any vectors $\u\equiv\vec ab$ and $\v\equiv\vec cd$
such that $f_*(\u) = f_*(\v)$.

\iind By theorem~3.25(i) (applied to $\G_1$) choose the point $d'$ of $\G_1$
such that $\vec ab = \vec c{d'}$.

\iind Then by what has just been proved $\vec{f(a)}{f(b)} = \vec{f(c)}{f(d')}$,

\iind but by hypothesis $\vec{f(a)}{f(b)} = \vec{f(c)}{f(d)}$,

\iind so by theorem~3.25(i) (applied to $\G_2$) $f(d) = f(d')$,

\iind so $d = d'$,

\iind so $\vec ab = \vec cd$.

\ind This shows that $\forall\u,\v\ (f_*(\u) = f_*(\v) \imp \u = \v)$.

\ind Thus $\forall\u,\v\ (\u = \v \iff f_*(\u) = f_*(\v))$.

\medbreak

\ind (ii)

\ind Consider any vectors $\u\equiv\vec ab$ and $\v\equiv\vec cd$.

\iind By theorem~3.25(i) choose the point $e$ of $\G_1$ such that $\vec ab =
\vec ce$.

\iind Then by part~(i) $\vec{f(a)}{f(b)} = \vec{f(c)}{f(e)}$,

\iind so
$$\eqqalign\quad{
\vec ab \apart \vec cd
&\iff \vec ce \apart \vec cd &\cr
&\iff e \apart d &\text{by theorem~3.26(iii)} \cr
&\iff f(e) \apart f(d) &\cr
&\iff \vec{f(c)}{f(e)} \apart \vec{f(c)}{f(d)} &\text{by theorem~3.26(iii)} \cr
&\iff \vec{f(a)}{f(b)} \apart \vec{f(c)}{f(d)}, &\cr
}$$

\iind i.e., $\u \apart \v \iff f_*(\u) \apart f_*(\v)$.

\ind This shows that $\forall\u,\v\ (\u \apart \v \iff f_*(\u) \apart f_*(\v))$.

\medbreak

\ind (iii)

\ind Consider any vectors $\u \equiv \vec ab$ and $\v \equiv \vec cd$.

\iind By theorem~3.25(i) choose the point $e$ of $\G_1$ such that $\vec cd =
\vec be$.

\iind Then by part~(i) $f_*(\v) \equiv \vec{f(c)}{f(d)} = \vec{f(b)}{f(e)}$,

\iind so $f_*(\u+\v) \equiv f_*(\vec ae) \equiv \vec{f(a)}{f(e)} \equiv
\vec{f(a)}{f(b)} + \vec{f(c)}{f(d)} \equiv f_*(\u) + f_*(\v)$.

\ind This shows that $\forall\u,\v\ f_*(\u+\v) \equiv f_*(\u)+f_*(\v)$.

\medbreak

\ind (iv)

\ind Consider any vector $\u \equiv \vec ab$.

\iind Then $f_*(-\u) \equiv f_*(\vec ba) \equiv \vec{f(b)}{f(a)}
\equiv -\vec{f(a)}{f(b)} \equiv -f_*(\u)$.

\ind This shows that $\forall\u\ f_*(-\u) \equiv -f_*(\u)$.

\medbreak

\ind (v)

\ind First, $\forall\u\ f_*(0\u) \equiv f_*(\0) \equiv \0 \equiv 0f_*(\u)$.

\ind By induction from part~(iii) $\forall\u\ \forall n:\Z^+\ f_*(n\u) \equiv
nf_*(\u)$.

\ind Then, using part~(iv), $\forall\u\ \forall n:\Z^+\ f_*((-n)\u) \equiv
f_*(n(-\u)) \equiv nf_*(-\u) \equiv n(-f_*(\u)) \equiv (-n)f_*(\u)$.

\ind Thus $\forall\u\ \forall n:\Z\ f_*(n\u) \equiv nf_*(\u)$.

\medbreak

\ind (vi)

\ind Consider any vectors $\u,\v$ such that $\u \isosense \v$.

\iind Choose points $a,b,c$ of $\G_1$ such that $\u = \vec ab$ and $\v = \vec
ac$ and $b \sim_a c$.

\iind Then by part~(i) $f_*(\u) = \vec{f(a)}{f(b)}$ and $f_*(\v) =
\vec{f(a)}{f(c)}$,

\iind and by theorem~7.11(v) $f(b) \sim_{f(a)} f(c)$,

\iind so $f_*(\u) \isosense f_*(\v)$.

\ind This shows that $\forall\u,\v\ (\u \isosense \v \imp f_*(\u) \isosense
f_*(\v))$.

\ind Conversely consider any vectors $\u,\v$ such that $f_*(\u) \isosense
f_*(\v)$.

\iind Choose any point $a$ of $\G_1$, and by theorem~3.25(i) choose the points
$b,c$ of $\G_1$ such that $\u = \vec ab$ and $\v = \vec ac$.

\iind Then by part~(i) $f_*(\u) = \vec{f(a)}{f(b)}$ and $f_*(\v) =
\vec{f(a)}{f(c)}$,

\iind so $f(b) \sim_{f(a)} f(c)$,

\iind so by theorem~7.11(iii) $b \sim_a c$,

\iind so $\u \isosense \v$.

\ind This shows that $\forall\u,\v\ (f_*(\u) \isosense f_*(\v) \imp \u \isosense
\v)$.

\ind Thus $\forall\u,\v\ (\u \isosense \v \iff f_*(\u) \isosense f_*(\v))$.

\medbreak

\ind (vii)

\ind Consider any vectors $\u,\v$ such that $\u \propapart \v$.

\iind Choose contralinear points $a,b,c$ of $\G_1$ such that $\u = \vec ab$ and
$\v = \vec ac$.

\iind Then by part~(i) $f_*(\u) = \vec{f(a)}{f(b)}$ and $f_*(\v) =
\vec{f(a)}{f(c)}$,

\iind and by theorem~7.7(iv) $f(a),f(b),f(c)$ are contralinear,

\iind so $f_*(\u) \propapart f_*(\v)$.

\ind This shows that $\forall\u,\v\ (\u \propapart \v \imp f_*(\u) \propapart
f_*(\v))$.

\ind Conversely consider any vectors $\u,\v$ such that $f_*(\u) \propapart
f_*(\v)$.

\iind Choose a point $a$ of $\G_1$ and then by theorem~3.25(i) choose the points
$b,c$ of $\G_1$ such that $\u = \vec ab$ and $\v = \vec ac$.

\iind By part~(i) $f_*(\u) = \vec{f(a)}{f(b)}$ and $f_*(\v) = \vec{f(a)}{f(c)}$,

\iind so $f(a),f(b),f(c)$ are contralinear,

\iind so by theorem~7.7(iii) $a,b,c$ are contralinear,

\iind so $\u \propapart \v$.

\ind This shows that $\forall\u,\v\ (f_*(\u) \propapart f_*(\v) \imp \u
\propapart \v)$.

\ind Thus $\forall\u,\v\ (\u \propapart \v \iff f_*(\u) \propapart f_*(\v))$.

\medbreak

\ind (viii)

\ind For any vectors $\u,\v$,
$$\eqqalign\quad{
\u \propto \v
&\iff \u,\v \apart \0 \and \NOT\, \u \propapart \v
&\text{by theorem~3.32(iv,v)} \cr
&\iff f_*(\u),f_*(\v) \apart \0 \and \NOT\, f_*(\u) \propapart f_*(\v)
&\text{by part~(vii)} \cr
&\iff f_*(\u) \propto f_*(\v)
&\text{by theorem~3.32(iv,v).} \cr
}$$

\medbreak

\ind (ix) is immediate.

This proves the theorem. \qed }

\theorem 7.32. For any monomorphism $f:\G_1\to\G_2$ of Euclidean
incidence-order-congruence geometries,

\item{(i)} $\forall\u,\v,\x,\y\ (\propA\u\v\x\y \iff
\propA{f_*(\u)}{f_*(\v)}{f_*(\x)}{f_*(\y)})$

\item{(ii)} $\forall\u,\v,\x,\y\ (\propB\u\v\x\y \iff
\propB{f_*(\u)}{f_*(\v)}{f_*(\x)}{f_*(\y)})$

\smallskip\f
where $\u,\v,\x,\y$ range over vectors of $\G_1$.

\indentedlayout{

\proof

Consider any monomorphism $f:\G_1\to\G_2$ of Euclidean
incidence-order-congruence geometries.

\ind (i)

\ind Consider any vectors $\u,\v,\x,\y$.

\iind Then by theorem~7.31
$$\eqalign{
\propA\u\v\x\y
&\iff \u \propto \v \and \x \propto \y \and \u \propapart \x
\and \x-\u \propto \y-\v \cr
&\iff f_*(\u) \propto f_*(\v) \and f_*(\x) \propto f_*(\y) \and f_*(\u)
\propapart f_*(\x)
\cr&\phantom{\iff}
\and f_*(\x-\u) \propto f_*(\y-\v) \cr
&\iff f_*(\u) \propto f_*(\v) \and f_*(\x) \propto f_*(\y) \and f_*(\u)
\propapart f_*(\x)
\cr&\phantom{\iff}
\and f_*(\x)-f_*(\u) \propto f_*(\y)-f_*(\v) \cr
&\iff \propA{f_*(\u)}{f_*(\v)}{f_*(\x)}{f_*(\y)}.
}$$

\ind This shows that $\forall\u,\v,\x,\y\ (\propA\u\v\x\y \iff
\propA{f_*(\u)}{f_*(\v)}{f_*(\x)}{f_*(\y)})$.

\medbreak

\ind (ii)

\ind Consider any vectors $\u,\v,\x,\y$ such that $\propB\u\v\x\y$.

\iind Choose vectors $\w,\z$ of $\G_1$ such that $\propA\u\v\w\z$ and
$\propA\w\z\x\y$.

\iind By part~(i) $\propA{f_*(\u)}{f_*(\v)}{f_*(\w)}{f_*(\z)}$ and
$\propA{f_*(\w)}{f_*(\z)}{f_*(\x)}{f_*(\y)}$,

\iind so $\propB{f_*(\u)}{f_*(\v)}{f_*(\x)}{f_*(\y)}$.

\ind This shows that $\forall\u,\v,\x,\y\ (\propB\u\v\x\y \imp
\propB{f_*(\u)}{f_*(\v)}{f_*(\x)}{f_*(\y)})$.

\ind Conversely consider any vectors $\u,\v,\x,\y$ such that
$\propB{f_*(\u)}{f_*(\v)}{f_*(\x)}{f_*(\y)}$.

\iind By theorem~3.35(ii) $f_*(\u) \propto f_*(\v)$ and $f_*(\u), f_*(\x) \apart
\0$,

\iind so by theorem~7.31(viii) $\u \propto \v$, and $\u,\x \apart \0$,

\iind so by theorem~3.32(xiv) choose a vector $\w$ of $\G_1$ such that
$\u,\x \propapart \w$.

\iind By theorem~3.33(i) choose the vector $\z$ of $\G_1$ such that
$\propA\u\v\w\z$.

\iind Then by part~(i) $\propA{f_*(\u)}{f_*(\v)}{f_*(\w)}{f_*(\z)}$,

\iind so by theorem~3.35(xii,x,xi) $\propB{f_*(\w)}{f_*(\z)}{f_*(\x)}{f_*(\y)}$.

\iind By theorem~7.31(vii) $f_*(\x) \propapart f_*(\w)$,

\iind so by theorem~3.35(xii) $\propA{f_*(\w)}{f_*(\z)}{f_*(\x)}{f_*(\y)}$,

\iind so by part~(i) $\propA\w\z\x\y$.

\iind Thus $\propB\u\v\x\y$.

\ind This shows that $\forall\u,\v,\x,\y\
(\propB{f_*(\u)}{f_*(\v)}{f_*(\x)}{f_*(\y)} \imp \propB\u\v\x\y)$.

\ind Thus $\forall\u,\v,\x,\y\ (\propB\u\v\x\y \iff
\propB{f_*(\u)}{f_*(\v)}{f_*(\x)}{f_*(\y)})$.

This proves the theorem. \qed }

\theorem 7.33. For any monomorphism $f:\G_1\to\G_2$ of Euclidean
incidence-order-congruence geometries,

\item{(i)} $\forall U:VR_1\ f_*(U) \in VR_2$

\item{(ii)} $\forall U,V: VR_1\ (f_*(U) < f_*(V) \iff U < V)$

\item{(iii)} $\forall U,V: VR_1\ f_*(U+V) = f_*(U)+f_*(V)$

\item{(iv)} $\forall U,V: VR_1\ f_*(UV) = f_*(U)f_*(V)$

\item{(v)} $\forall U: VR_1\ f_*(+U) = +f_*(U)$

\smallskip\f
where $VR_1,VR_2$ are the sets of vector ratios of $\G_1,\G_2$ respectively.

\indentedlayout{

\proof

Consider any monomorphism $f:\G_1\to\G_2$ of Euclidean
incidence-order-congruence geometries.

\ind (i)

\ind Consider any vector ratio $U \equiv (\u,\v)$ in $\G_1$.

\iind Then $\u \isosense \v$,

\iind so by theorem~7.31(vi) $f_*(\u) \isosense f_*(\v)$,

\iind so $f_*(U) \equiv (f_*(\u),f_*(\v)) \in VR_2$.

\ind This shows that $\forall U:VR_1\ f_*(U) \in VR_2$.

\medbreak

\ind (ii)

\ind Consider any vector ratios $U \equiv (\u,\v)$ and $V$ in $\G_1$.

\iind Then $\u \isosense \v$, so $\v \apart \0$,

\iind so by theorem~3.38(iii) choose the vector $\x$ such that $\x \isosense
\v$ and $V = (\x,\v)$.

\iind Then
$$\eqqalign\quad{
f_*(U) < f_*(V)
&\iff (f_*(\u),f_*(\v)) < (f_*(\x),f_*(\v)) &\text{by theorem~7.31(i)} \cr
&\iff f_*(\x)-f_*(\u) \isosense f_*(\v) &\text{by theorem~3.42(viii)} \cr
&\iff f_*(\x-\u) \isosense f_*(\v) &\text{by theorem~7.31(iii,iv)} \cr
&\iff \x-\u \isosense \v &\text{by theorem~7.31(vi)} \cr
&\iff (\u,\v) < (\x,\v) &\text{by theorem~3.42(viii)} \cr
&\iff U < V. & \cr
}$$

\ind This shows that $\forall U,V: VR_1\ (f_*(U) < f_*(V) \iff U < V)$.

\medbreak

\ind (iii)

\ind Consider any vector ratios $U \equiv (\u,\v)$ and $V$ in $\G_1$.

\iind Then $\u \isosense \v$, so $\v \apart \0$,

\iind so by theorem~3.38(iii) choose the vector $\x$ such that $\x \isosense
\v$ and $V = (\x,\v)$.

\iind Then by theorem~7.31(vi) $f_*(\u),f_*(\x) \isosense f_*(\v)$,

\iind and $f_*(U) \equiv (f_*(\u),f_*(\v))$ and by theorem~7.31(i) $f_*(V) =
(f_*(\x),f_*(\v))$,

\iind and by theorem~3.39(ii) $U+V = (\u+\x,\v)$,

\iind so
$$\eqqalign\quad{
f_*(U+V) &= f_*(\u+\x,\v) &\text{by theorem~7.31(i)} \cr
&\equiv (f_*(\u+\x),f_*(\v)) &\cr
&= (f_*(\u)+f_*(\x),f_*(\v)) &\text{by theorem~7.31(iii)} \cr
&= (f_*(\u),f_*(\v)) + (f_*(\x),f_*(\v)) &\text{by theorem~3.39(ii)} \cr
&= f_*(U) + f_*(V) &\text{by theorem~3.39(iii).} \cr
}$$

\ind This shows that $\forall U,V: VR_1\ f_*(U+V) = f_*(U)+f_*(V)$.

\medbreak

\ind (iv)

\ind Consider any vector ratios $U$ and $V \equiv (\v,\w)$ in $\G_1$.

\iind Then $\v \isosense \w$, so $\v \apart \0$,

\iind so by theorem~3.38(iii) choose the vector $\u$ such that $\u \isosense
\v$ and $U = (\u,\v)$.

\iind Then by theorem~7.31(vi) $f_*(\u) \isosense f_*(\v) \isosense f_*(\w)$,

\iind and by theorem~7.31(i) $f_*(U) = (f_*(\u),f_*(\v))$, and $f_*(V) \equiv
(f_*(\v),f_*(\w))$,

\iind and by theorem~3.40(ii) $UV = (\u,\w)$,

\iind so
$$\eqqalign\quad{
f_*(UV) &= f_*(\u,\w) &\text{by theorem~7.31(i)} \cr
&\equiv (f_*(\u),f_*(\w)) &\cr
&= (f_*(\u),f_*(\v)) \times (f_*(\v),f_*(\w)) &\text{by theorem~3.40(ii)} \cr
&= f_*(U) f_*(V) &\text{by theorem~3.40(iii).} \cr
}$$

\ind This shows that $\forall U,V: VR_1\ f_*(UV) = f_*(U)f_*(V)$.

\medbreak

\ind (v)

\ind Consider any vector ratio $U$ in $\G_1$.

\iind Now $+U \equiv (U+W,W)$, for some $W:VR_1$,

\iind and $+f_*(U) \equiv (f_*(U)+W',W')$, for some $W':VR_2$,

\iind so by part~(iii) and theorem~3.45(ii) $f_*(+U) \equiv (f_*(U+W),f_*(W)) =
(f_*(U)+f_*(W),f_*(W)) = (f_*(U)+W',W') \equiv +f_*(U)$.

\ind This shows that $\forall U:VR_1\ f_*(+U) = +f_*(U)$.

This proves the theorem. \qed }

\theorem 7.34. For any monomorphism $f:\G_1\to\G_2$ of Euclidean
incidence-order-congruence geometries, $f_*:\DVR_1\to\DVR_2$ is a monomorphism
of their ordered fields of directed vector ratios.

\indentedlayout{

\proof Consider any monomorphism $f:\G_1\to\G_2$ of Euclidean
incidence-order-congruence geometries.

\ind For any directed vector ratios $x \equiv (U,V)$ and $y \equiv
(U',V')$ in $\G_1$,
$$\eqqalign\quad{
f_*(x) < f_*(y)
&\iff (f_*(U),f_*(V)) < (f_*(U'),f_*(V')) &\cr
&\iff f_*(U)+f_*(V') < f_*(V)+f_*(U') &\cr
&\iff f_*(U+V') < f_*(V+U') &\text{by theorem~7.33(iii)} \cr
&\iff U+V' < V+U' &\text{by theorem~7.33(ii)} \cr
&\iff x < y. &\cr
}$$

\ind For any directed vector ratios $x \equiv (U,V)$ and $y \equiv
(U',V')$ in $\G_1$,
$$\eqqalign\ {
f_*(x+y) &\equiv f_*(U+U',V+V')
\equiv (f_*(U+U'),f_*(V+V')) &\cr
&= (f_*(U)+f_*(U'),f_*(V)+f_*(V')) &\text{by theorem~7.33(iii)}\cr
&\equiv (f_*(U),f_*(V)) + (f_*(U'),f_*(V'))
\equiv f_*(x) + f_*(y). &\cr
}$$

\ind For any directed vector ratios $x \equiv (U,V)$ and $y \equiv
(U',V')$ in $\G_1$,
$$\hskip-17pt\eqqalign{\hskip-39pt}{
f_*(xy) &\equiv f_*(UU'+VV',UV'+VU')
\equiv (f_*(UU'+VV'),f_*(UV'+VU')) &\cr
&= (f_*(U)f_*(U')+f_*(V)f_*(V'), f_*(U)f_*(V')+f_*(V)f_*(U'))
&\text{by theorem~7.33(iii,iv)}\cr
&\equiv (f_*(U),f_*(V)) \times (f_*(U'),f_*(V'))
\equiv f_*(x)f_*(y). &\cr
}$$

\ind Thus $f_*:\DVR_1\to\DVR_2$ is a monomorphism.

This proves the theorem. \qed }

\theorem 7.35.

\item{(i)} for any Euclidean incidence-order-congruence geometry $\G$,
$(id_\G)_* = id_{\DVR}$;

\item{(ii)} For any Euclidean incidence-order-congruence geometries
$\G_1,\G_2,\G_3$ and any monomorphisms $f:\G_2\to\G_3$ and $g:\G_1\to\G_2$, $(f
\circ g)_* = f_* \circ g_* : \DVR_1\to \DVR_3$;

\smallskip\f
where $\DVR,\DVR_1,\DVR_3$ are the ordered fields of directed vector
ratios corresponding to $\G,\G_1,\G_3$.

\indentedlayout{

\proof Immediate. \qed }

\theorem 7.36. For any monomorphism $f:\G_1\to\G_2$ of Euclidean
incidence-order-congruence geometries,

\smallskip

\item{(i)} for any positive line segments $A,B$ in $\G_1$, $f_*(M^B_{1,A}) =
M^{f_*(B)}_{2,f_*(A)}$,

\item{(ii)} for any line $l$ in $\G_1$ and separate
points $0,1\from l$, $\forall a \from l\ f_*(i_1(a)) = i_2(f(a))$,

\smallskip\f
where $M_1$ and $M_2$ are the Euclidean length-measurement functions on
$\G_1,\G_2$ (see \S5.8); and $i_1:points(l)\to\DVR_1$ is the coordinate function
on $l$ determined by $0$ and $1$, and $i_2:points(f(l))\to\DVR_2$ is the
coordinate function on $f(l)$ determined by $f(0)$ and $f(1)$ (see \S3.7).

\indentedlayout{

\proof

Consider any monomorphism $f:\G_1\to\G_2$ of Euclidean
incidence-order-congruence geometries.

\medskip

\ind (i)

\ind Consider any positive line segments $A,B$ in $\G_1$,

\iind Then $M^B_{1,A} \equiv +(\v,\u)$, where vectors $\u,\v$ in $\G_1$ are
chosen such that $\mod\u \cong A$ and $\mod\v \cong B$ and $\u \isosense \v$.

\iind By theorem~7.31(ix) and theorem~7.30(i) $\mod{f_*(\u)} \equiv f_*(\mod\u)
\cong f_*(A)$ and $\mod{f_*(\v)} \equiv f_*(\mod\v) \cong f_*(B)$,

\iind and by theorem~7.31(vi) $f_*(\u) \isosense f_*(\v)$,

\iind so by theorem~7.33(v)
$$ f_*(M^B_{1,A})
\equiv f_*(+(\v,\u))
= +f_*(\v,\u)
\equiv +(f_*(\v),f_*(\u))
\equiv M^{f_*(B)}_{2,f_*(A)}. $$

\ind This shows that $\forall A,B\ f_*(M^B_{1,A}) = M^{f_*(B)}_{2,f_*(A)}$.

\medskip

\ind (ii)

\ind Consider any line $l$ in $\G_1$, and any separate points $0,1\from l$.

\iind Define $l' \equiv f(l)$ and $0' \equiv f(0)$ and $1' \equiv f(1)$.

\iind I shall also use \ic{$0$} and \ic{$1$} for the zero and unit elements of
$\DVR_1$, and \ic{$0'$} and \ic{$1'$} for the zero and unit elements of
$\DVR_2$.

\iind By theorem~7.34 $f_*:\DVR_1\to\DVR_2$ is an ordered field monomorphism.

\iind Consider any point $a \from l$.

\iiind Define $a' \equiv f(a)$.

\iiind Then $0 < a \OR a < 1$, using the ordering on $\Cal P_{0,1}(l)$.

\iiind Suppose $0 < a$.

\iiiind This means $\T(0,1,0,a)$,

\iiiind so by theorem~7.11(vi) $\T(0',1',0',a')$,

\iiiind so by theorem~3.31(xi) $\vec 01 \isosense \vec 0a$ and $\vec{0'}{1'}
\isosense \vec{0'}{a'}$,

\iiiind so by theorem~3.53(v) $i_1(a) = (i_1(a)-i_1(0))(i_1(1)-i_1(0))\inv =
+(\vec 0a,\vec 01)$ and $i_2(a') = (i_2(a')-i_2(0'))(i_2(1')-i_2(0'))\inv =
+(\vec{0'}{a'},\vec{0'}{1'})$.

\iiiind Thus
$$\eqqalign{\hskip-30pt}{
f_*(i_1(a)) &= f_*(+(\vec 0a,\vec 01))
= +f_*(\vec 0a,\vec 01) &\text{by theorem~7.33(v)} \cr
&\equiv +(f_*(\vec 0a),f_*(\vec 01))
\equiv +(\vec{0'}{a'},\vec{0'}{1'})
= i_2(a'). &\cr
}$$

\iiind This shows that $0 < a \imp f_*(i_1(a)) = i_2(a')$.

\iiind Suppose $a < 1$.

\iiiind This means $\T(0,1,a,1)$,

\iiiind so by theorem~7.11(vi) $\T(0',1',a',1')$,

\iiiind so by theorem~3.31(xi) $\vec 01 \isosense \vec a1$ and $\vec{0'}{1'}
\isosense \vec{a'}{1'}$,

\iiiind so by theorem~3.53(v) $1-i_1(a) = (i_1(1)-i_1(a))(i_1(1)-i_1(0))\inv =
+(\vec a1,\vec 01)$ and $1'-i_2(a') = (i_2(1')-i_2(a'))(i_2(1')-i_2(0'))\inv =
+(\vec{a'}{1'},\vec{0'}{1'})$.

\iiiind Thus
$$\eqqalign{\hskip-70pt}{
f_*(i_1(a)) &= f_*(1) - f_*(+(\vec a1,\vec 01)) &\cr
&= 1' - +f_*(\vec a1,\vec 01) &\text{by theorem~7.33(v)} \cr
&\equiv 1' - +(f_*(\vec a1),f_*(\vec 01))
\equiv 1' - +(\vec{a'}{1'},\vec{0'}{1'})
= i_2(a'). &\cr
}$$

\iiind This shows that $a < 1 \imp f_*(i_1(a)) = i_2(a')$.

\iiind Thus in both cases $f_*(i_1(a)) = i_2(a') \equiv i_2(f(a))$.

\iind This shows that $\forall a\from l\ f_*(i_1(a)) = i_2(f(a))$.

\ind This proves part~(ii).

This proves the theorem. \qed }

\theorem 7.37. For any monomorphism $f:\G_1\to\G_2$ of Euclidean
incidence-order-congruence geometries, with ordered fields of directed
vector ratios $\DVR_1$ and $\DVR_2$, $f_*:\DVR_1\to\DVR_2$ is an isomorphism iff
$f:\G_1\to\G_2$ is, and in that case $(f\inv)_* = (f_*)\inv$.

\indentedlayout{

\proof

Consider any monomorphism $f:\G_1\to\G_2$ of Euclidean
incidence-order-congruence geometries, with ordered fields of directed
vector ratios $\DVR_1,\DVR_2$.

\ind Suppose $f:\G_1\to\G_2$ is an isomorphism.

\iind Then $f\inv:\G_2\to\G_1$ is a monomorphism,

\iind so by theorem~7.34 $f_*:\DVR_1\to\DVR_2$ and $(f\inv)_*:\DVR_2\to\DVR_1$
are monomorphisms,

\iind and by theorem~7.35(i,ii)
$f_* \circ (f\inv)_* = (f \circ f\inv)_* = (id_{\G_2})_* = id_{\DVR_2}$,

\iind and $(f\inv)_* \circ f_* = (f\inv \circ f)_*
= (id_{\G_1})_* = id_{\DVR_1}$,

\iind so $f_*$ is an isomorphism, with $(f\inv)_* = (f_*)\inv$.

\ind This shows that if $f$ is an isomorphism then so is $f_*$, with $(f\inv)_*
= (f_*)\inv$.

\ind Suppose $f_*:\DVR_1\to\DVR_2$ is an isomorphism.

\iind Consider any line $l:\L_1$.

\iiind Choose separate points $0,1 \from l$.

\iiind Define $0' \equiv f(0)$ and $1' \equiv f(1)$ and $l' \equiv f(l) = 0'1'$.

\iiind Then $f|_{points(l)}:points(l)\to points(l')$.

\iiind Construct the coordinate function $i_1:points(l)\to\DVR_1$ determined by
$0,1$, and the coordinate function $i_2:points(l')\to\DVR_2$ determined by
$0',1'$, as in \S3.7.

\iiind By theorem~7.36(ii) $\forall a\from l\ f_*(i_1(a)) = i_2(f(a))$,

\iiind so $f|_{points(l)} = i_2\inv \circ f_* \circ i_1:points(l) \to
points(l')$,

\iiind which is a bijection.

\iind This shows that, for any line $l:\L_1$, $f|_{points(l)}:points(l)\to
points(f(l))$ is surjective.

\iind Hence by theorem~7.15 $f:\G_1\to\G_2$ is an isomorphism.

\ind This shows that if $f_*$ is an isomorphism then so is $f$.

This proves the theorem. \qed }

\theorem 7.38.

\item{(i)} For any Pythagorean substantial ordered fields $\Cal R_1$ and $\Cal
R_2$, $\IOCG(\Cal R_1) \iso \IOCG(\Cal R_2)$ iff $\Cal R_1 \iso \Cal R_2$.

\item{(ii)} For any Euclidean incidence-order-congruence geometries $\G_1$ and
$\G_2$, with ordered fields of directed vector ratios $\DVR_1$ and
$\DVR_2$, $\G_1 \iso \G_2$ iff $\DVR_1 \iso \DVR_2$.

\indentedlayout{

\proof

(i)

Consider any Pythagorean substantial ordered fields $\Cal R_1$ and $\Cal R_2$.

\ind Suppose $\Cal R_1 \iso \Cal R_2$.

\iind Choose an isomorphism $f:\Cal R_1 \to \Cal R_2$.

\iind By theorem~7.28(iii) $f^*:\IOCG(\Cal R_1) \to \IOCG(\Cal R_2)$ is an
isomorphism,

\iind so $\IOCG(\Cal R_1) \iso \IOCG(\Cal R_2)$.

\ind This shows that if $\Cal R_1 \iso \Cal R_2$ then
$\IOCG(\Cal R_1) \iso \IOCG(\Cal R_2)$.

\ind Conversely suppose $\IOCG(\Cal R_1) \iso \IOCG(\Cal R_2)$.

\iind Choose an isomorphism $f:\IOCG(\Cal R_1) \to \IOCG(\Cal R_2)$.

\iind By theorem~7.37 $f_*:\DVR_1 \to \DVR_2$ is an isomorphism between their
 ordered fields of directed vector ratios.

\iind By theorem~3.77(ii) $\DVR_1 \iso \Cal R_1$ and $\DVR_2 \iso \Cal R_2$.

\iind So $\Cal R_1 \iso \Cal R_2$.

\ind This shows that if $\IOCG(\Cal R_1) \iso \IOCG(\Cal R_2)$ then
$\Cal R_1 \iso \Cal R_2$.

This proves part~(i).

\medbreak

(ii)

Consider any Euclidean incidence-order-congruence geometries $\G_1$ and $\G_2$,
with ordered fields of directed vector ratios $\DVR_1$ and $\DVR_2$.

\ind By theorem~7.24 (choosing arbitrary orthonormal coordinate frames), $\G_1
\iso \IOCG(\DVR_1)$ and $\G_2 \iso \IOCG(\DVR_2)$.

\ind By part~(i), $\IOCG(\DVR_1) \iso \IOCG(\DVR_2) \iff \DVR_1 \iso \DVR_2$.

\ind So $\G_1 \iso \G_2 \iff \DVR_1 \iso \DVR_2$.

This proves part~(ii). \qed }

\subhead{7.6. The completeness axiom}

\defn An Archimedean incidence-order-congruence geometry $\G$ is \i{complete}
iff it satisfies the axiom

\smallskip

\item{7.1} For any Archimedean incidence-order-congruence geometry $\G'$, any
monomorphism $f:\G\to\G'$ is an isomorphism.

\medbreak\f
This is based on Hilbert's axiom of completeness: \ic{To a system of points,
straight lines, and planes, it is impossible to add other elements in such a
manner that the system thus generalized shall form a new geometry obeying all of
the five groups of axioms. In other words, the elements of geometry form a
system which is not susceptible of extension, if we regard the five groups of
axioms as valid.} [11, \S8]

In this section $\Cal R_0 \equiv \orf{}$ is the ordered field of real numbers. Since
$\Cal R_0$ is Pythagorean and substantial we can construct the standard triple
model $\G_0 \equiv \IOCG(\Cal R_0)$. By theorem~6.5 $\G_0$ is Archimedean.

\theorem 7.39. $\G_0$ is complete.

\indentedlayout{

\proof

We take $\G_0 \equiv \IOCG(\Cal R_0) \equiv \iocgeom{_0}$, where $\Cal R_0$ is
the ordered field of Dedekind reals.

Consider any Archimedean incidence-order-congruence geometry $\G=\iocgeom{}$ and
any monomorphism $f:\G_0\to\G$. (We must show $f$ is surjective and hence an
isomorphism.)

\ind (I shall write \ic{theorem~1.4$_{\G_0}$} to mean theorem~1.4 applied to
$\G_0$, and \ic{theorem~1.4} (without subscript) to mean theorem~1.4 applied to
$\G$. I shall write relations such as $\apart$, $=$, $\in$ and contralinearity
without subscripts, since there will be no ambiguity whether they apply to
$\G_0$ or $\G$. )

\def\g{} 

\medbreak

\ind \under{Claim: $\forall l:\L_0\ \forall a\from f(l)\ \exists a_0:\P_0\
f(a_0)=a$.}

\ind Consider any line $l:\L_0$ and any point $a \from f(l)$.

\iind Then $l \equiv (b,c)$, for some points $b,c:\P_0$ such that $b\apart c$.

\iind Recall the isomorphism of ordered abelian groups,
$i:\Cal R_0 \to \Cal P_{b,c}(l)$, defined in theorem~5.83.

\iind Define $F=f\circ i:\R\to\P$.

\iind Then $F$ respects apartness and is positively injective,

\iind and $\forall t:\R\ F(t) \in f(l)$.~(1)

\iind Consider any $s,t,u:\R$ such that $s < t < u$.

\iiind Then $i(s) < i(t) < i(u)$,

\iiind so by theorem~4.109(ii) $\B_0(i(s),i(t),i(u))$,

\iiind so $\B(F(s),F(t),F(u))$.

\iind This shows that $\forall s,t,u:\R\ (s<t<u \imp \B(F(s),F(t),F(u)))$.~(2)

\iind Consider any $s,t,u,v:\R$ such that $t,v > 0$.

\iiind Then $s < s+t < s+t+v$,

\iiind so by (2) $\B(F(s),F(s+t),F(s+t+v))$.

\iiind Also $u < u+v$ and $s+t < s+t+v$,

\iiind so $i(u) < i(u+v)$ and $i(s+t) < i(s+t+v)$,

\iiind and $i(u+v) - i(u) = i(v) = i(s+t+v) - i(s+t)$,

\iiind so by theorem~4.111(i) $\seg{i(u)}{i(u+v)} \cong_0
\seg{i(s+t)}{i(s+t+v)}$,

\iiind so $\seg{F(u)}{F(u+v)} \cong \seg{F(s+t)}{F(s+t+v)}$.

\iiind Thus by definition $\seg{F(s)}{F(s+t)} + \seg{F(u)}{F(u+v)} \equiv
\seg{F(s)}{F(s+t+v)}$.

\iind This shows that $\forall s,u:\R\ \forall t,v:\R^+\ \seg{F(s)}{F(s+t)} +
\seg{F(u)}{F(u+v)} \equiv \seg{F(s)}{F(s+t+v)}$,

\iind so by induction $\forall n:\Z^+\ \forall s:\R\ \forall t:\R^+\
n\cdot\seg{F(s)}{F(s+t)} \equiv \seg{F(s)}{F(s+\rat nt)}$.~(3)

\iind Also, by (2), $\B(F(\rat{-1}),F(\rat 0),F(\rat 1))$,

\iind so by theorem~2.1(iii) $F(\rat 0) \apart a \OR \B(F(\rat{-1}),a,F(\rat
1))$,

\iind so by theorem~2.1(v) $\B(F(\rat{-1}),F(\rat 0),a) \OR \B(a,F(\rat
0),F(\rat 1)) \OR \B(F(\rat{-1}),a,F(\rat 1))$.

\iind Suppose $\B(F(\rat{-1}),F(\rat 0),a)$.

\iiind By the Archimedean axiom~(6.2) choose $n:\Z^+$ such that
$n\cdot\seg{F(\rat 0)}{F(\rat 1)} \longer \seg{F(\rat 0)}a$.

\iiind Since $\B(F(\rat{-1}),F(\rat 0),a)$ and, by (2), $\B(F(\rat{-1}),F(\rat
0),F(\rat n))$, we have $a \sim_{F(\rat 0)} F(\rat n)$.

\iiind By (3), $\seg{F(\rat 0)}a \shorter n\cdot\seg{F(\rat 0)}{F(\rat 1)}
\equiv \seg{F(\rat 0)}{F(\rat n)}$,

\iiind so by theorem~4.3(v) $\B(F(\rat 0),a,F(\rat n))$,

\iiind so $\exists u,v:\Q\ (u<v \and \B(F(\rat u),a,F(\rat v)))$.

\iind This shows that $\B(F(\rat{-1}),F(\rat 0),a) \imp \exists u,v:\Q\ (u<v
\and \B(F(\rat u),a,F(\rat v)))$.

\iind Similarly, $\B(a,F(\rat 0),F(\rat 1)) \imp \exists u,v:\Q\ (u<v \and
\B(F(\rat u),a,F(\rat v)))$.

\iind It is immediate that $\B(F(\rat{-1}),a,F(\rat 1)) \imp \exists u,v:\Q\
(u<v \and \B(F(\rat u),a,F(\rat v)))$.

\iind Thus in all three cases $\exists u,v:\Q\ (u<v \and \B(F(\rat u),a,F(\rat
v)))$.

\iind Choose such rationals $u,v$.

\iind Define sets $L \equiv \comp{q:\Q}{\B(F(\rat q),a,F(\rat v))}$ and
$U \equiv \comp{q:\Q}{\B(F(\rat u),a,F(\rat q))}$.

\iind Note that $u:L$ and $v:U$.~(4)

\iind Consider any $t:\R$ such that $\B(F(t),a,F(\rat v))$.

\iiind Then $F(t) \apart F(\rat v)$,

\iiind so, since $F$ respects apartness, $t \apart \rat v$,

\iiind so $\rat v < t \OR t < \rat v$.

\iiind Suppose $\rat v < t$.

\iiiind Since $\rat u < \rat v < t$, (2) gives $\B(F(\rat u),F(\rat v),F(t))$,

\iiiind so, since $\B(F(\rat u),a,F(\rat v))$, this gives $\B_4(F(\rat
u),a,F(\rat v),F(t))$, so $\B(a,F(\rat v),F(t))$,

\iiiind contradicting $\B(F(t),a,F(\rat v))$.

\iiind This rules out the case $\rat v < t$.

\iiind Thus in fact $t < \rat v$.

\iind This shows that $\forall t:\R\ (\B(F(t),a,F(\rat v)) \imp t < \rat
v)$.~(5)

\iind Consider any rationals $q,r$ such that $q < r$ and $r:L$.

\iiind Thus $\B(F(\rat r),a,F(\rat v))$,

\iiind so by (5) $\rat q < \rat r < \rat v$,

\iiind so by (2) $\B(F(\rat q),F(\rat r),F(\rat v))$,

\iiind so $\B_4(F(\rat q),F(\rat r),a,F(\rat v))$, so $\B(F(\rat q),a,F(\rat
v))$,

\iiind so $q:L$.

\iind This shows that $\forall q,r:\Q\ (q < r \and r:L \imp q:L)$~(6)

\iind Consider any $q:L$.

\iiind Then $\B(F(\rat q),a,F(\rat v))$,

\iiind so by (5) $\rat q < \rat v$, so $q < v$.

\iiind By the Archimedean axiom~(6.2) choose $n:\Z^+$ such that
$n\cdot\seg{F(\rat q)}a \longer \seg{F(\rat q)}{F(\rat v)}$.

\iiind Choose a rational $r \equiv q + \frac{v-q}{n+1}$,

\iiind then $q < r < v$,

\iiind so by (2) $\B(F(\rat q),F(\rat r),F(\rat v))$,

\iiind so $a \sim_{F(\rat q)} F(\rat r)$.

\iiind Also, by theorem~4.98(v) and (3), $n\cdot\seg{F(\rat q)}{F(\rat r)}
\shorter (n+1)\cdot\seg{F(\rat q)}{F(\rat r)} \equiv \seg{F(\rat q)}{F(\rat v)}
\shorter n\cdot\seg{F(\rat q)}a$,

\iiind so by theorem~4.98(iv) $\seg{F(\rat q)}{F(\rat r)} \shorter \seg{F(\rat
q)}a$,

\iiind so by theorem~4.3(v) $\B(F(\rat q),F(\rat r),a)$,

\iiind so, since $\B(F(\rat q),a,F(\rat v))$, this gives $\B_4(F(\rat q),F(\rat
r),a,F(\rat v))$, so $\B(F(\rat r),a,F(\rat v))$,

\iiind so $r:L$.

\iiind Thus $\exists r>q\ r:L$.

\iind This shows that $\forall q:L\ \exists r>q\ r:L$.~(7)

\iind By (4), (6) and (7), $L$ is an inhabited lower segment.~(8)

\iind Similarly $U$ is an inhabited upper segment.~(9)

\iind Consider any rational $q:L,U$.

\iiind Thus $\B(F(\rat q),a,F(\rat v))$ and $\B(F(\rat u),a,F(\rat q))$.

\iiind Together with $\B(F(\rat u),a,F(\rat v))$, this contradicts
theorem~2.1(ix).

\iind This shows that $\NOT\exists q:\Q\ q:L,U$.~(10)

\iind Consider any rationals $q,r$ such that $q < r$.

\iiind Since $F$ is positively injective, $F(\rat q) \apart F(\rat r)$,

\iiind so $a \apart F(\rat q);F(\rat r)$.

\iiind Suppose $a \apart F(\rat q)$.

\iiiind Since $\B(F(\rat u),a,F(\rat v))$, theorem~2.1(v) gives $\B(F(\rat
q),a,F(\rat v)) \OR \B(F(\rat u),a,F(\rat q))$,

\iiiind so $q:L \OR q:U$.

\iiiind Since $U$ is an upper segment, $q:U \imp r:U$.

\iiiind So $q:L \OR r:U$.

\iiind This shows that $a \apart F(\rat q) \imp q:L \OR r:U$.

\iiind Similarly $a \apart F(\rat r) \imp q:L \OR r:U$.

\iiind Thus in both cases $q:L \OR r:U$.

\iind This shows that $\forall q,r:\Q\ (q < r \imp q:L \OR r:U)$.~(11)

\iind By (8), (9), (10), (11), $(L,U)$ is a Dedekind real, which we
call $t$.

\iind Suppose $F(t) \apart a$.

\iiind Since $\B(F(\rat u),a,F(\rat v))$, theorem~2.1(v) gives $\B(F(t),a,F(\rat
v)) \OR \B(F(\rat u),a,F(t))$.

\iiind Suppose $\B(F(t),a,F(\rat v))$.

\iiiind Then by (5) $t < \rat v$.

\iiiind By the Archimedean axiom~(6.2) choose $n:\Z^+$ such that
$n\cdot\seg{F(t)}a \longer \seg{F(t)}{F(\rat v)}$.

\iiiind Choose a real number $s \equiv t + \frac{\rat v-t}{\rat{n+1}} > t$.

\iiiind Since $\Cal R_0$ is Archimedean, by theorem~0.35(iii) choose a
rational number $q$ such that $t < \rat q < s$.

\iiiind Then $t < \rat q < s < \rat v$,

\iiiind so by (2) $\B(F(t),F(\rat q),F(\rat v))$,

\iiiind so $F(\rat q) \sim_{F(t)} a$.

\iiiind Also, by (2), $\B(F(t),F(\rat q),F(s))$,

\iiiind so by theorem~4.3(ii) $\seg{F(t)}{F(\rat q)} \shorter \seg{F(t)}{F(s)}$.

\iiiind Hence, by theorem~4.98(iv,v) and (3), $n\cdot\seg{F(t)}{F(\rat q)}
\shorter n\cdot\seg{F(t)}{F(s)}
\shorter (n+1)\cdot\seg{F(t)}{F(s)}
\equiv \seg{F(t)}{F(\rat v)} \shorter n\cdot\seg{F(t)}a$,

\iiiind so by theorem~4.98(iv) $\seg{F(t)}{F(\rat q)} \shorter \seg{F(t)}a$,

\iiiind so by theorem~4.3(v) $\B(F(t),F(\rat q),a)$,

\iiiind so, since $\B(F(t),a,F(\rat v))$, this gives $\B_4(F(t),F(\rat
q),a,F(\rat v))$, so $\B(F(\rat q),a,F(\rat v))$,

\iiiind so $q:L$,

\iiiind so, by definition of $t$, this means $\rat q < t$,

\iiiind contradicting $t < \rat q$.

\iiind This rules out the case $\B(F(t),a,F(\rat v))$.

\iiind Similarly we rule out the other case, $\B(F(\rat u),a,F(t))$.

\iiind This is a contradiction.

\iind This shows that $F(t) = a$.

\iind So, taking $a_0 \equiv i(t):\P_0$, we have $\exists a_0:\P_0\ f(a_0)=a$.

\ind This shows that $\forall l:\L_0\ \forall a\from f(l)\ \exists a_0:\P_0\
f(a_0)=a$, as claimed.

\medbreak

\ind Then by theorem~7.15 $f$ is an io-isomorphism,

\ind so it is surjective, so it is an ioc-isomorphism.

This shows that, for any Archimedean $\G$, any monomorphism $f:\G_0\to\G$ is an
isomorphism,

i.e., $\G_0$ is complete. \qed }

\theorem 7.40.

\item{(i)} For any Euclidean Archimedean incidence-order-congruence geometry
$\G$ and any orthonormal coordinate frame $(a,b_1,b_2,b_3)$ for $\G$, there is a
unique monomorphism $f:\G\to\G_0$ such that $f(a) = (0,0,0)$ and $f(b_1) =
(1,0,0)$ and $f(b_2) = (0,1,0)$ and $f(b_3) = (0,0,1)$.

\item{(ii)} Any Euclidean complete Archimedean incidence-order-congruence
geometry is isomorphic to $\G_0$.

\indentedlayout{

\proof

(i)

Consider any Euclidean complete Archimedean incidence-order-congruence geometry
$\G$ and any orthonormal coordinate frame $(a,b_1,b_2,b_3)$ for $\G$.

\ind Construct $\DVR$, the ordered field of directed vector ratios for
$\G$.

\ind By theorem~6.2 $\DVR$ is Archimedean.

\ind By theorem~7.26 choose the monomorphism $g:\G\to\IOCG(\DVR)$ for
$\G$ such that $g(a)=(0,0,0)$ and $g(b_1)=(1,0,0)$ and $g(b_2)=(0,1,0)$ and
$g(b_3)=(0,0,1)$.

\ind By theorem~0.40 $\Cal R_0$ is maximum-complete (as an ordered field),

\ind so choose the ordered field monomorphism $h:\DVR\to\Cal R_0$.

\ind By theorem~7.27 $h^*:\IOCG(\DVR)\to\IOCG(\Cal R_0)\equiv \G_0$ is a
monomorphism.

\ind Define a monomorphism $f \equiv h^* \circ g:\G\to\G_0$.

\ind Then $f(a) = h^*(g(a)) = h^*(0,0,0) = (h(0),h(0),h(0)) = (0,0,0)$ and
similarly $f(b_1) = (1,0,0)$ and $f(b_2) = (0,1,0)$ and $f(b_3) = (0,0,1)$.

\ind Uniqueness of $f$ is given by theorem~7.25.

This proves part~(i).

\medskip

(ii)

Consider any Euclidean complete Archimedean incidence-order-congruence geometry
$\G$.

\ind By theorem~4.77(i) choose an orthonormal coordinate frame $(a,b_1,b_2,b_3)$
for $\G$.

\ind By part~(i) construct the monomorphism $f:\G\to\G_0$ such that
$f(a) = (0,0,0)$ and $f(b_1) = (1,0,0)$ and $f(b_2) = (0,1,0)$ and $f(b_3) =
(0,0,1)$.

\ind Since $\G$ is complete $f$ is an isomorphism, i.e., $\G\iso\G_0$.

This shows that any Euclidean complete Archimedean incidence-order-congruence
geometry is isomorphic to $\G_0$. \qed }

\theorem 7.41.

\item{(i)} For any Pythagorean and Archimedean ordered field $\Cal R$,
$\IOCG(\Cal R)$ is complete iff $\Cal R$ is Cauchy-complete.

\item{(ii)} For any Euclidean and Archimedean incidence-order-congruence
geometry $\G$, with ordered field $\DVR$ of directed vector ratios, $\G$
is complete iff $\DVR$ is Cauchy-complete.

\indentedlayout{

\proof

(i)

Consider any Pythagorean and Archimedean ordered field $\Cal R$.

\ind Suppose $\IOCG(\Cal R)$ is complete.

\iind Consider any Archimedean ordered field $\Cal R'$ and any monomorphism
$f:\Cal R\to\Cal R'$.

\iiind By theorem~7.27 $f^*:\IOCG(\Cal R)\to\IOCG(\Cal R')$ is a
monomorphism,

\iiind so, since $\IOCG(\Cal R)$ is complete, $f^*$ is an isomorphism,

\iiind so by theorem~7.28(iii) $f$ is an isomorphism.

\iind This shows that any monomorphism $f:\Cal R\to\Cal R'$, for any
Archimedean ordered field $\Cal R'$, is an isomorphism.

\iind This means that $\Cal R$ is a maximal-complete ordered field.

\iind So by theorem~0.40 $\Cal R$ is Cauchy-complete.

\ind This shows that if $\IOCG(\Cal R)$ is complete then $\Cal R$ is
Cauchy-complete.

\ind Suppose $\Cal R$ is Cauchy-complete.

\iind By theorem~0.40 $\Cal R \iso \Cal R_0$,

\iind so by theorem~7.38(i) $\IOCG(\Cal R) \iso \IOCG(\Cal R_0) \equiv \G_0$,

\iind and by theorem~7.39 $\G_0$ is complete,

\iind and hence so is $\IOCG(\Cal R)$.

\ind This shows that if $\Cal R$ is Cauchy-complete then $\IOCG(\Cal R)$ is
complete.

This proves part~(i).

\medbreak

(ii)

Consider any Euclidean and Archimedean incidence-order-congruence geometry $\G$,
with ordered field $\DVR$ of directed vector ratios.

\ind By theorem~7.24 (choosing an arbitrary orthonormal coordinate frame), $\G
\iso \IOCG(\DVR)$.

\ind By theorem~5.59 $\DVR$ is Pythagorean.

\ind By theorem~6.2 $\DVR$ is Archimedean.

\ind Hence by part~(i) $\IOCG(\DVR)$ is complete iff $\DVR$ is Cauchy-complete.

\ind Thus $\G$ is complete iff $\DVR$ is Cauchy-complete.

This proves part~(ii). \qed }

\medbreak\f
Now consider an incidence-order-congruence geometry $\G$ and a line $l$ in $\G$,
with separate points $0,1\from l$. As in \S4.13 define the ordered
abelian group (oag) with halves $\Cal P_{0,1}(l)$. Recall from theorem~4.115(ii)
that all the oags $\Cal P_{0,1}(l)$ are isomorphic, regardless of the choice of
$l,0,1$.

\theorem 7.42. If $\G$ is Archimedean and if the oags $\Cal P_{0,1}(l)$ are
Cauchy-complete then $\G$ is complete.

\indentedlayout{

\proof

Suppose $\G$ is Archimedean and the oags $\Cal P_{0,1}(l)$ are Cauchy-complete.

\ind We have $\G \equiv \iocgeom{}$.

\ind Consider any Archimedean incidence-order-congruence geometry
$\G'\equiv\iocgeom{'}$ and any monomorphism $f:\G\to\G'$. (I shall drop the
primes on all relation symbols.)

\iind Consider any line $l:\L$.

\iiind Choose separate points $0,1 \in l$.

\iiind Define $l' \equiv f(l)$ and $0' \equiv f(0)$ and $1' \equiv f(1)$.

\iiind By theorem~7.19 $f|_{points(l)}:\Cal P_{0,1}(l)\to\Cal P_{0',1'}(l')$ is
an oag homomorphism,

\iiind and in fact since $f$ is positively injective $f|_{points(l)}$ is an oag
monomorphism.

\iiind By theorem~6.11 $\Cal P_{0,1}(l)$ and $\Cal P_{0',1'}(l')$ are
Archimedean.

\iiind By hypothesis $\Cal P_{0,1}(l)$ is Cauchy-complete,

\iiind and so by theorem~0.39 it is maximal-complete (as an oag with
halves),

\iiind so $f|_{points(l)}:\Cal P_{0,1}(l)\to\Cal P_{0',1'}(l')$ is an oag
isomorphism,

\iiind so $\forall a':\P'\ (a' \in l' \imp \exists a:\P\ a' = f(a))$.

\iind This shows that $\forall l:\L\ \forall a':\P'\ (a' \in f(l) \imp
\exists a:\P\ a' = f(a))$.

\iind Hence by theorem~7.15 $f$ is an isomorphism.

\ind This shows that $\G$ is complete.

This proves the theorem. \qed }

\newpage

\ifx\globalsisloaded\relax\else
\let\globalsisloaded=\relax\fi

\def\runninghead{\S8: Ruler and compasses constructions}

\head{Chapter 8: Ruler and Compasses Constructions}

\bigbreak\f
\S8.1. Geometric constructions using intersection and transfer of line segments

\f
\S8.2. Extension of constructibility to lines and planes

\f
\S8.3. Constructibility for numbers

\f
\S8.4. Relation between geometric and numeric constructibility

\f
\S8.5. Extension of numeric constructibility to square roots

\f
\S8.6. Geometric constructions using compasses

\f
\S8.7. Relation between geometric constructibility using compasses and
numeric constructibility using square roots

\f
\S8.8. Conclusion

\bigskip\f
This chapter is concerned with the question of which points can be constructed
from a set of given points using a limited set of geometric construction
operations. A great many constructions can be carried out with just two simple
operations: taking the intersection of a point and a line ($C_1$), and
transferring a line segment ($C_2$). Later we shall add a third, more powerful
operation: constructing a point using compasses ($C_3$). Our aim is to show that
a point can be constructed from given points iff its coordinates can be
constructed from the coordinates of the given points by certain numeric
operations, namely, addition, subtraction, multiplication, division and taking
square roots. This allows us to use our knowledge of number fields to show that
certain geometric constructions (squaring a given circle, trisecting a given
angle, doubling the volume of a given cube) cannot be carried out using
$C_1,C_2,C_3$ -- although I shall not take the argument that far in this
chapter.

My theory follows Hilbert's [11, \S36--7]; however, I see a difficulty with his
treatment. His constructions rely on making an arbitrary choice of points on a
given line, or of lines passing through a given point; these arbitrary choices
appear to undermine the principle that each geometric construction step should
correspond to an algebraic operation on the coordinates. I shall cope with this
problem by relying on a coordinate frame, which is assumed to be available in
the background; the arbitrary choices are made with the help of this frame (see
\S8.2, theorem~8.4 especially).

In this chapter we work in a given Euclidean incidence-order-congruence
geometry, $\G\equiv\iocgeom{}$. $\G$ defines a Pythagorean ordered field
$\DVR$ of directed vector ratios (see theorem~3.49, theorem~5.41 and
theorem~5.59). For notational convenience I shall call this field $\Cal R \equiv
\orf{}$ in this chapter, and call its elements \i{numbers}; but it should be
remembered that this need not be the field of real numbers.

We shall be considering subgeometries of $\G$ (as defined in \S7.3). A
subgeometry $\G' \equiv \iocgeom{'}$ is called \i{full} iff $\forall a,b\ (a:\P'
\and a = b \imp b:\P')$ and $\forall l,m\ (l:\L' \and l=m \imp m:\L')$ and
$\forall P,Q\ (P:\Pl' \and P=Q \imp Q:\Pl')$.

\subhead{8.1. Geometric constructions using intersection and transfer of line
segments}

\defn Define geometric construction functions $C_1$ (\i{construction
using intersection}) and $C_2$ (\i{construction using transfer of line
segments}) as follows.

\blob For any plane $P$ and any line $l$ such that $P \meets l$, define
$C_1(P,l)$ as the point $a$ such that $P \meets_a l$.

\blob For any separate points $a,b$, and any separate points $c,d$, define
$C_2(a,b,c,d)$ as the point $e$ such that $\B(a,b,e)$ and $\seg cd \cong \seg
be$. This point exists by axiom~4.2 and is unique by theorem~4.3(iii).

\defn A point $a:\P$ is \i{constructible using $C_1,C_2$} from a set of
points $S \subseteq \P$ iff the relation $S \constrB a$ holds, where $\constrB$
is the minimum relation satisfying the clauses
$$\eqalignno{
&\forall a,b\ (a=b \imp \set a \constrB b) &(1) \cr
&\forall S,T\ \forall a,b\ (S \constrB a \and \set a \cup T \constrB b \imp
S \cup T \constrB b) &(2) \cr
&\forall S,T\ \forall a\ (S \subseteq T \and S \constrB a \imp T \constrB a)
&(3) \cr
&\forall^\text{cl} a,b,c\ \forall^\# d,e\ (abc \meets de \imp \set{a,b,c,d,e}
\constrB C_1(abc,de)) &(4) \cr
&\forall^\#a,b\ \forall^\#c,d\ \set{a,b,c,d} \constrB C_2(a,b,c,d). &(5)
}$$

\subhead{8.2. Extension of constructibility to lines and planes}
We shall extend the concept of constructibility to include lines and planes as
well as points.

At the same time we shall also choose an orthonormal coordinate frame,
$(a_0,b_1,b_2,b_3)$, in accordance with theorem~4.77(i). By theorem~5.23(i) this
is a coordinate frame, i.e., a contraplanar quadruple of points. This frame is
chosen once and for all. We wish these points to be always available to us for
use in geometric constructions, without our having to invoke them explicitly, so
they will be hard-wired into the new constructibility relation $\constrE$.

\defn $\PLP \equiv \P \cup \L \cup \Pl$.

\defn A point, line or plane $u:\PLP$ is \i{constructible using $C_1,C_2$} from
a set of points, lines and planes $S \subseteq \PLP$ iff the relation $S
\constrE u$ holds, where $\constrE$ is the minimum relation satisfying the
clauses
$$\eqalignno{
&\forall u,v:\PLP\ (u=v \imp \set u \constrE v) &(1) \cr
&\forall S,T\subseteq\PLP\ \forall u,v:\PLP\ (S \constrE u \and \set u \cup T
\constrE v \imp
S \cup T \constrE v) &(2) \cr
&\forall S,T\subseteq\PLP\ \forall u:\PLP\ (S \subseteq T \and S \constrE u
\imp T \constrE u) &(3) \cr
&\emptyset \constrE a_0,\quad \emptyset \constrE b_1, \quad
\emptyset \constrE b_2, \quad
\emptyset \constrE b_3 &(4) \cr
&\forall l\ \forall^\# a,b\from l\ \set{a,b} \constrE l &(5) \cr
&\forall P\ \forall^\text{cl} a,b,c \from P\ \set{a,b,c} \constrE P &(6) \cr
&\forall P\ \forall l\ (P \meets l \imp \set{P,l} \constrE C_1(P,l)) &(7) \cr
&\forall^\#a,b\ \forall^\#c,d\ \set{a,b,c,d} \constrE C_2(a,b,c,d). &(8)
}$$

\medbreak\f
I shall next establish the connection between the relation $\constrE$ on $\PLP$
and the relation $\constrB$ on points. Roughly speaking, a statement such as
$\set{P,l,a} \constrE m$ really means
$\set{a_0,b_1,b_2,b_3,c_1,c_2,c_3,d_1,d_2,a} \constrB e_1,e_2$, where
$a_0,b_1,b_2,b_3$ are the points of the given coordinate frame, $c_1,c_2,c_3$
are contralinear points such that $P=c_1c_2c_3$, $d_1,d_2$ are separate points
such that $l=d_1d_2$, and $e_1,e_2$ are separate points such that $m=e_1e_2$.
The latter statement must hold for \i{all} such points $c_1,c_2,c_3 \from P$ and
$d_1,d_2 \from l$ and for \i{some} such points $e_1,e_2 \from m$.

To make this precise we introduce the following relation $\content$.

\defn A relation $\content$ is defined between sets of points and sets of
points, lines and planes by
$$\eqalign{
\forall T\subseteq\P\ \forall S\subseteq\PLP\ \ (T \content S \iff\
&a_0,b_1,b_2,b_3:T
\and \forall a:S\ a:T
\and \forall l:S\ \exists^\# a,b\from l\ a,b:T
\cr&
\and \forall P:S\ \exists^\text{cl} a,b,c\from P\ a,b,c:T).
}$$
(Thus $T \content S$ could be read as \ic{$T$ is the point content of $S$};
e.g., $\set{a_0,b_1,b_2,b_3,c_1,c_2,c_3,\allowbreak d_1,\allowbreak
d_2,\allowbreak a} \content \set{P,l,a}$, in the above example.)

\theorem 8.1.

\item{(i)} $\forall T,T' \subseteq \P\ \forall S \subseteq \PLP\ (T \content
S \and T \subseteq T' \imp T' \content S)$

\item{(ii)} $\forall T \subseteq \P\ \forall S,S' \subseteq \PLP\ (T \content
S \and S' \subseteq S \imp T \content S')$

\item{(iii)} $\forall T,T' \subseteq \P\ \forall S,S' \subseteq \PLP\
(T \content S \and T' \content S' \imp T \cup T' \content S \cup S')$

\indentedlayout{

\proof These are immediate. \qed }

\medbreak\f
The next theorem gives the connection between $\constrE$ and $\constrB$, as
promised.

\theorem 8.2.

\item{(i)} $\forall S \subseteq \PLP\ \forall a\ (S \constrE a \imp \forall T
\content S\ T \constrB a)$

\item{(ii)} $\forall S \subseteq \PLP\ \forall l\ (S \constrE l \imp \forall T
\content S\ \exists^\# a,b\from l\ T \constrB a,b)$

\item{(iii)} $\forall S \subseteq \PLP\ \forall P\ (S \constrE P \imp \forall T
\content S\ \exists^\text{cl} a,b,c\from P\ T \constrB a,b,c)$

\smallskip\f
or equivalently

\smallskip

\item{(iv)} $\forall S\subseteq\PLP\ \forall u:\PLP\ (S \constrE u \imp
\forall T \content S\ \exists c,d,e\ (\set{a_0,b_1,b_2,b_3,c,d,e} \content \set
u \and T \constrB c,d,e))$

\indentedlayout{

\proof

The equivalence of (i)$\and$(ii)$\and$(iii) to (iv) follows from the definition
of $\content$.

Define a relation $\constrstar$ between subsets of $\PLP$ and elements of $\PLP$
by
$$\eqalign{
&\forall S\subseteq\PLP\ \forall a\ (S \constrstar a \iff \forall T \content S\
T
\constrB a) \cr
&\forall S\subseteq\PLP\ \forall l\ (S \constrstar l \iff \forall T \content S\
\exists^\# a,b\from l\ T \constrB a,b) \cr
&\forall S\subseteq\PLP\ \forall P\ (S \constrstar P \iff \forall T \content S\
\exists^\text{cl} a,b,c\from P\ T \constrB a,b,c)
}$$
or equivalently by
$$\eqalign{
\forall S\subseteq\PLP\ \forall u:\PLP\ (&S \constrstar u \iff \cr
&\forall T \content S\ \exists c,d,e\ (\set{a_0,b_1,b_2,b_3,c,d,e} \content \set
u \and T \constrB c,d,e)).
}$$
I shall show that $\constrstar$ satisfies the defining clauses (1--8) of
$\constrE$.

\smallbreak

\under{(1) $\forall u,v:\PLP\ (u=v \imp \set u \constrstar v)$}

Consider any points $a,b$ such that $a=b$.

\ind Consider any set of points $T$ such that $T \content \set a$.

\iind Then $a:T$,

\iind and $\set a \constrB b$,

\iind so $T \constrB b$.

\ind This shows that $\forall T \content \set a\ T \constrB b$,

\ind i.e., $\set a \constrstar b$.

This shows that $\forall a,b\ (a = b \imp \set a \constrstar b)$.

Consider any lines $l,m$ such that $l = m$.

\ind Consider any set of points $T$ such that $T \content \set l$.

\iind Choose separate points $a,b\in l$ such that $a,b:T$.

\iind Then $T \constrB a,b$,

\iind so $\exists^\# a,b\from m\ T \constrB a,b$.

\ind This shows that $\forall T \content \set l\ \exists^\# a,b\from m\ T
\constrB a,b$,

\ind i.e., $\set l \constrstar m$.

This shows that $\forall l,m\ (l = m \imp \set l \constrstar m)$.

Consider any planes $P,Q$ such that $P = Q$.

\ind Consider any set of points $T$ such that $T \content \set P$.

\iind Choose contralinear points $a,b,c\in P$ such that $a,b,c:T$.

\iind Then $T \constrB a,b,c$,

\iind so $\exists^\text{cl} a,b,c\from Q\ T \constrB a,b,c$.

\ind This shows that $\forall T \content \set P\ \exists^\text{cl} a,b,c\from Q\
T \constrB a,b,c$,

\ind i.e., $\set P \constrstar Q$.

This shows that $\forall P,Q\ (P = Q \imp \set P \constrstar Q)$.

This completes the proof of $\forall u,v:\PLP\ (u=v \imp \set u \constrstar v)$.

\medbreak

\under{(2) $\forall S,T\subseteq\PLP\ \forall u,v:\PLP\ (S \constrstar u \and
\set u \cup T \constrstar v \imp S \cup T \constrstar v)$}

Consider any sets $S,T \subseteq \PLP$ and any $u,v:\PLP$ such that $S
\constrstar u$ and $\set u \cup T \constrstar v$.

\ind Consider any set of points $U$ such that $U \content S \cup T$.

\iind Then $U \content S$ and $U \content T$.

\iind Since $S \constrstar u$ choose points $c,d,e$ such that
$\set{a_0,b_1,b_2,b_3,c,d,e} \content \set u$ and $U \constrB c,d,e$.

\iind Then by theorem~8.1(iii) $\set{a_0,b_1,b_2,b_3,c,d,e} \cup U \content \set
u \cup T$,

\iind and since $a_0,b_1,b_2,b_3:U$ we may simplify this to $\set{c,d,e} \cup U
\content \set u \cup T$,

\iind so since $\set u \cup T \constrstar v$ choose points $c',d',e'$ such
that $\set{a_0,b_1,b_2,b_3,c',d',e'} \content \set v$ and $\set{c,d,e} \cup U
\constrB c',d',e'$.

\iind Then $U \constrB c',d',e'$.

\iind Thus $\exists c',d',e'\ (\set{a_0,b_1,b_2,b_3,c',d',e'} \content \set v
\and U \constrB c',d',e')$.

\ind This shows that $\forall U\ (U \content S \cup T \imp \exists c',d',e'\
(\set{a_0,b_1,b_2,b_3,c',d',e'} \content \set v \and U \constrB c',d',e'))$,

\ind i.e., $S \cup T \constrstar v$.

This shows that $\forall S,T\subseteq\PLP\ \forall u,v:\PLP\ (S \constrstar u
\and \set u \cup T \constrstar v \imp S \cup T \constrstar v)$.

\medbreak

\under{(3) $\forall S,T\subseteq\PLP\ \forall u:\PLP\ (S \subseteq T \and S
\constrstar u \imp T \constrstar u)$}

Consider any sets $S,T\subseteq\PLP$ and any $u:\PLP$ such that $S \subseteq T$
and $S \constrstar u$.

\ind Then $\forall U\content S\ \exists c,d,e\ (\set{a_0,b_1,b_2,b_3,c,d,e}
\content \set u \and U \constrB c,d,e)$,

\ind so $\forall U\content T\ \exists c,d,e\ (\set{a_0,b_1,b_2,b_3,c,d,e}
\content \set u \and U \constrB c,d,e)$,

\ind i.e., $T \constrstar u$.

This shows that $\forall S,T\subseteq\PLP\ \forall u:\PLP\ (S \subseteq T \and S
\constrstar u \imp T \constrstar u)$.

\medbreak

\under{(4) $\emptyset \constrstar a_0,b_1,b_2,b_3$}

Consider any set of points $T \content \emptyset$.

\ind Then $a_0,b_1,b_2,b_3:T$,

\ind so $T \constrB a_0,b_1,b_2,b_3$.

This shows that $\emptyset \constrstar a_0,b_1,b_2,b_3$.

\medbreak

\under{(5) $\forall l\ \forall^\# a,b\from l\ \set{a,b} \constrstar l$}

Consider any line $l$ and any separate points $a,b \in l$.

\ind Consider any set of points $T \content \set{a,b}$.

\iind Then $a,b:T$,

\iind so $T \constrB a,b$,

\iind so $\exists^\# c,d\from l\ T \constrB c,d$.

\ind This shows that $\forall T \content \set{a,b}\ \exists^\# c,d\from l\ T
\constrB c,d$,

\ind i.e., $\set{a,b} \constrstar l$.

This shows that $\forall l\ \forall^\# a,b\from l\ \set{a,b} \constrstar l$.

\medbreak

\under{(6) $\forall P\ \forall^\text{cl} a,b,c \from P\ \set{a,b,c} \constrstar
P$}

Consider any plane $P$ and any contralinear points $a,b,c \in P$.

\ind Consider any set of points $T \content \set{a,b,c}$.

\iind Then $a,b,c:T$,

\iind so $T \constrB a,b,c$,

\iind so $\exists^\text{cl} d,e,f\from P\ T \constrB d,e,f$.

\ind This shows that $\forall T \content \set{a,b,c}\ \exists^\text{cl}
d,e,f\from P\ T \constrB d,e,f$,

\ind i.e., $\set{a,b,c} \constrstar P$.

This shows that $\forall P\ \forall^\text{cl} a,b,c \from P\ \set{a,b,c}
\constrstar P$.

\medbreak

\under{(7) $\forall P\ \forall l\ (P \meets l \imp \set{P,l} \constrstar
C_1(P,l))$}

Consider any plane $P$ and any line $l$ such that $P \meets l$.

\ind Consider any set of points $T \content \set{P,l}$.

\iind Choose contralinear points $a,b,c\in P$ and separate points $d,e\in
l$ such that $a,b,c,d,e:T$.

\iind Then $\set{a,b,c,d,e} \constrB C_1(P,l)$,

\iind so $T \constrB C_1(P,l)$.

\ind This shows that $\forall T \content \set{P,l}\ T \constrB C_1(P,l)$,

\ind i.e., $\set{P,l} \constrstar C_1(P,l)$.

This shows that $\forall P\ \forall l\ (P \meets l \imp \set{P,l} \constrstar
C_1(P,l))$.

\medbreak

\under{(8) $\forall^\#a,b\ \forall^\#c,d\ \set{a,b,c,d} \constrstar
C_2(a,b,c,d)$}

Consider any separate points $a,b$ and any separate points $c,d$.

\ind Consider any set of points $T \content \set{a,b,c,d}$.

\iind Then $a,b,c,d:T$,

\iind and $\set{a,b,c,d} \constrB C_2(a,b,c,d)$,

\iind so $T \constrB C_2(a,b,c,d)$.

\ind This shows that $\forall T \content \set{a,b,c,d}\ T \constrB
C_2(a,b,c,d)$,

\ind i.e., $\set{a,b,c,d} \constrstar C_2(a,b,c,d)$.

This shows that $\forall^\#a,b\ \forall^\#c,d\ \set{a,b,c,d} \constrstar
C_2(a,b,c,d)$.

\medbreak

Thus $\constrstar$ satisfies all the defining clauses of $\constrE$,

but $\constrE$ is the minimum such relation,

so $\forall S \subseteq \PLP\ \forall u\ (S \constrE u \imp S \constrstar u)$,

which gives all parts of the theorem. \qed }

\theorem 8.3.

\item{(i)} $\exists a\ \emptyset \constr a$

\item{(ii)} $\forall a\ \exists b\ (\emptyset \constr b \and a \apart b)$

\item{(iii)} $\forall a,b,c\ \exists d\ (\emptyset \constr d \and a,b,c \apart
d)$

\item{(iv)} $\forall l\ \exists a\ (\emptyset \constr a \and a \out l)$

\item{(v)} $\forall l,m\ \exists a\ (\emptyset \constr a \and a \out
l,m)$

\item{(vi)} $\forall P\ \exists a\ (\emptyset \constr a \and a \out P)$

\indentedlayout{

\proof

(i)

By definition $\emptyset \constr a_0$,

so $\exists a\ \emptyset \constr a$.

\medbreak

(ii)

Consider any point $a$.

\ind Since $a_0 \apart b_1$ we have $a_0 \apart a \OR a \apart b_1$,

\ind so choose $b$ as $a_0$ or $b_1$ respectively.

\ind In each case $\emptyset \constr b$ and $a \apart b$.

\ind Thus $\exists b\ (\emptyset \constr b \and a \apart b)$.

This shows that $\forall a\ \exists b\ (\emptyset \constr b \and a \apart b)$.

\medbreak

(iii)

Consider any points $a,b,c$.

\ind Since $\apart\!(a_0,b_1,b_2,b_3)$, by theorem~0.4 choose $d$ as one of
$a_0,b_1,b_2,b_3$ such that $a,b,c \apart d$.

\ind In each case $\emptyset \constr d$.

\ind Thus $\exists d\ (\emptyset \constr d \and a,b,c \apart d)$.

This shows that $\forall a,b,c\ \exists d\ (\emptyset \constr d \and a,b,c
\apart d)$.

\medbreak

(iv)

Consider any line $l$.

\ind Since $a_0,b_1,b_2$ are contralinear, $a_0;b_1;b_2 \out l$,

\ind so choose $a$ as $a_0$ or $b_1$ or $b_2$ respectively.

\ind In each case $\emptyset \constr a$ and $a \out l$.

\ind Thus $\exists a\ (\emptyset \constr a \and a \out l)$.

This shows that $\forall l\ \exists a\ (\emptyset \constr a \and a \out l)$.

\medbreak

(v)

Consider any lines $l,m$.

\ind Since $\apart\!(a_0b_1,a_0b_2,a_0b_3)$, by theorem~0.4 choose
$i:\set{1,2,3}$ such that $a_0b_i \apart l,m$.

\ind Construct the point $b^* \equiv C_2(b_i,a_0,b_i,a_0)$, giving
$\B(b_i,a_0,b^*)$.

\ind Since $a_0b_i \apart l$ we have $b_i;a_0 \out l$ and $a_0;b^* \out l$ and
$b_i;b^* \out l$,

\ind so $b_i,a_0 \out l \OR a_0,b^* \out l \OR b_i,b^* \out l$.

\ind Similarly, since $a_0b_i \apart m$, we have
$b_i,a_0 \out m \OR a_0,b^* \out m \OR b_i,b^* \out m$.

\ind So choose a point $a$ as one of $b_i,a_0,b^*$ that lies out of $l$ and
$m$.

\ind Then $\emptyset \constr b_i,a_0,b^*,a$.

This shows that $\forall l,m\ \exists a\ (\emptyset \constr a \and a \out l,m)$.

\medbreak

(vi)

Consider any plane $P$.

\ind Since $a_0,b_1,b_2,b_3$ are contraplanar, $a_0;b_1;b_2;b_3 \out P$,

\ind so choose $a$ as $a_0$ or $b_1$ or $b_2$ or $b_3$ respectively.

\ind In each case $\emptyset \constr a$ and $a \out P$.

\ind Thus $\exists a\ (\emptyset \constr a \and a \out P)$.

This shows that $\forall P\ \exists a\ (\emptyset \constr a \and a \out P)$.
\qed }

\theorem 8.4.

\item{(i)} $\forall l\ \exists^\# a,b\from l\ \set l \constr a,b$

\item{(ii)} $\forall l\ \forall a\ \exists b\from l\sm a\ \set l \constr b$

\item{(iii)} $\forall P\ \exists^\text{cl} a,b,c\from P\ \set P \constr a,b,c$

\item{(iv)} $\forall P\ \forall a\ \exists b\from P\sm a\ \set P \constr b$

\item{(v)} $\forall P\ \forall l\ \exists a\from P\sm l\ \set P \constr a$

\medskip\f
(Recall that \ic{$b\in l\sm a$} means $b \in l \and b \apart a$, \ic{$b\in P\sm
a$} means $b \in P \and b \apart a$, and \ic{$a\in P\sm l$} means $a \in P \and
a \out l$.)

\indentedlayout{

\proof

First we construct six points, $c_{12}, c_{13}, c_{21}, c_{23}, c_{31}, c_{32}$.

Construct $b_1^* \equiv C_2(b_1,a_0,b_1,a_0)$, giving $\B(b_1,a_0,b^*_1)$ and
$\seg{b_1}{a_0} \cong \seg{a_0}{b^*_1}$.

Then $b^*_1 \in a_0b_1$, whereas $b_2 \out a_0b_1$, so $b^*_1 \apart b_2$,

so construct $c_{12} \equiv C_2(b^*_1,b_2,b^*_1,b_2)$, giving
$\B(b^*_1,b_2,c_{12})$ and $\seg{b^*_1}{b_2} \cong \seg{b_2}{c_{12}}$.

Then $\emptyset \constr b^*_1, c_{12}$.

By theorem~4.38(i) $a_0$ is a midpoint of $b_1$ and $b^*_1$, and $b_2$ is a
midpoint of $b^*_1$ and $c_{12}$,

so by theorem~5.31(i) $2\vec{b^*_1}{a_0} = \vec{b^*_1}{b_1}$ and
$2\vec{b^*_1}{b_2} = \vec{b^*_1}{c_{12}}$,

so $\vec{b_1}{c_{12}} = \vec{b^*_1}{c_{12}} - \vec{b^*_1}{b_1} =
2\vec{b^*_1}{b_2} - 2\vec{b^*_1}{a_0} = 2(\vec{b^*_1}{b_2} - \vec{b^*_1}{a_0}) =
2\vec{a_0}{b_2}$,

so since $a_0 \apart b_2$ theorem~3.32(xiii) gives $\vec{b_1}{c_{12}} =
2\vec{a_0}{b_2} \propto \vec{a_0}{b_2}$,

so $b_1 \apart c_{12}$ and $b_1c_{12} \preparallel a_0b_2$;

but $b_1 \out a_0b_2$, so $b_1c_{12} \apart a_0b_2$, so by theorem~3.4(iv)
$b_1c_{12} \parallel a_0b_2$.

Also $b^*_1 \in a_0b_1 \liesin a_0b_1b_2, a_0b_3b_1$, so $c_{12} \in b^*_1b_2
\liesin a_0b_1b_2$.

Also $b_2 \out a_0b_3b_1$, so $b^*_1b_2 \meets_{b^*_1} a_0b_3b_1$, so $c_{12}
\out a_0b_3b_1$.

Similarly we construct $c_{ij}$, for all $i,j:\set{1,2,3}$ where $i \ne j$, such
that $\emptyset \constr c_{ij}$ and $b_i \apart c_{ij}$ and $b_ic_{ij} \parallel
a_0b_j$ and $c_{ij} \in a_0b_ib_j$ and $c_{ij} \out a_0b_kb_i$ (where $k \ne
i,j$).

Since $b_1c_{12} \liesin a_0b_1b_2$ and $c_{13} \out a_0b_1b_2$ we have $c_{13}
\out b_1c_{12}$, so $b_1c_{12} \meets_{b_1} b_1c_{13}$,

so, since $b_1c_{12} \parallel a_0b_2$ and $b_1c_{13} \parallel a_0b_3$ and
$a_0b_2 \meets a_0b_3$, theorem~3.8(iv) gives $b_1c_{12}c_{13} \preparallel
a_0b_2b_3$,

so since $b_1 \out a_0b_2b_3$ theorem~3.5(iv) gives $b_1c_{12}c_{13} \parallel
a_0b_2b_3$.

Similarly $b_2c_{23}c_{21} \parallel a_0b_3b_1$ and $b_3c_{31}c_{32} \parallel
a_0b_1b_2$.

(i)

Consider any line $l$.

\ind By theorem~3.61(ii) $a_0b_1b_2;a_0b_2b_3;a_0b_3b_1 \meets l$.

\ind Suppose $a_0b_1b_2 \meets l$.

\iind Then since $b_3c_{31}c_{32} \parallel a_0b_1b_2$ theorem~3.2(vii) gives
$b_3c_{31}c_{32} \meets l$.

\iind Construct the points $a \equiv C_1(a_0b_1b_2,l)$ and $b \equiv
C_1(b_3c_{31}c_{32},l)$,

\iind giving $a_0b_1b_2 \meets_a l$ and $b_3c_{31}c_{32} \meets_b l$.

\iind Then $\set l \constr a,b$ and $a,b \in l$ and $a \apart b$.

\iind Thus $\exists^\# a,b\from l\ \set l \constr a,b$.

\ind This shows that $a_0b_1b_2 \meets l \imp \exists^\# a,b\from l\ \set l
\constr a,b$.

\ind The same conclusion follows from $a_0b_2b_3 \meets l$ and from
$a_0b_3b_1 \meets l$.

\ind Thus in all three cases $\exists^\# a,b\from l\ \set l \constr a,b$.

This shows that $\forall l\ \exists^\# a,b\from l\ \set l \constr a,b$.

\medbreak

(ii)

Consider any line $l$ and any point $a$.

\ind By part~(i) construct separate points $b',b''\in l$ such that
$\set l \constr b',b''$.

\ind Then $b' \apart a \OR a \apart b''$,

\ind so choose a point $b$ as $b'$ or $b''$ such that $b \apart a$.

\ind Thus $\exists b\from l\sm a\ \set l \constr b$.

This shows that $\forall l\ \forall a\ \exists b\from l\sm a\ \set l \constr b$.

\medbreak

(iii)

Consider any plane $P$.

\ind By theorem~3.61(i) $P \meets a_0b_1;a_0b_2;a_0b_3$.

\ind Suppose $P \meets a_0b_1$.

\iind Since $b_2c_{21},b_3c_{31} \parallel a_0b_1$ theorem~3.2(vi) gives
$P \meets b_2c_{21}$ and $P \meets b_3c_{31}$,

\iind so construct the points $a \equiv C_1(P,a_0b_1)$ and $b \equiv
C_1(P,b_2c_{21})$ and $c \equiv C_1(P,b_3c_{31})$,

\iind giving $P \meets_a a_0b_1$ and $P \meets_b b_2c_{21}$ and $P \meets_c
b_3c_{31}$.

\iind Then $\set P \constr a,b,c$ and $a,b,c \in P$.

\iind Since $a_0b_1 \parallel b_2c_{21}$ we have $a \apart b$.

\iind Since $b_3 \out a_0b_1b_2$ we have $b_3c_{31} \liesout a_0b_1b_2$,

\iind so since $a_0b_1 \liesin a_0b_1b_2$ and $a_0b_1 \parallel b_3c_{31}$
theorem~2.36(ix) gives $a_0b_1b_2 \parallel b_3c_{31}$,

\iind so $c \out a_0b_1b_2$,

\iind but $a \in a_0b_1 \liesin a_0b_1b_2$ and $b \in b_2c_{21} \liesin
a_0b_1b_2$, so $ab \liesin a_0b_1b_2$,

\iind so $c \out ab$.

\iind Thus $\exists^\text{cl} a,b,c\from P\ \set P \constr a,b,c$.

\ind This shows that $P \meets a_0b_1 \imp \exists^\text{cl} a,b,c\from P\ \set
P \constr a,b,c$.

\ind The same conclusion follows from $P \meets a_0b_2$ and from $P \meets
a_0b_3$.

\ind Thus in all three cases $\exists^\text{cl} a,b,c\from P\ \set P \constr
a,b,c$.

This shows that $\forall P\ \exists^\text{cl} a,b,c\from P\ \set P \constr
a,b,c$

\medbreak

(iv)

Consider any plane $P$ and any point $a$.

\ind By part~(iii) choose contralinear points $c,d,e \from P$ such that $\set
P \constrB c,d,e$.

\ind Then $c \apart a \OR a \apart d$,

\ind so choose a point $b$ as $c$ or $d$, such that $b \apart a$.

\ind Thus $\exists b\from P\sm a\ \set P \constr b$.

This shows that $\forall P\ \forall a\ \exists b\from P\sm a\ \set P \constr b$.

\medbreak

(v)

Consider any plane $P$ and any line $l$.

\ind By part~(iii) choose contralinear points $b,c,d \from P$ such that $\set
P \constrB b,c,d$.

\ind Then $b;c;d \out l$,

\ind so choose a point $a$ as one of $b,c,d$ such that $a \out l$.

\ind Thus $\exists a\from P\sm l\ \set P \constr a$.

This shows that $\forall P\ \forall l\ \exists a\from P\sm l\ \set P \constr a$.
\qed }

\theorem 8.5. $\forall P \equiv abc\ \exists d\from P\ (\set{b,c} \constr d
\and c \sim_{ab,P} d \and b \simapart_{ac,P} d)$

\indentedlayout{

\proof

Consider any plane $P \equiv abc$.

\ind Construct the point $d \equiv C_2(b,c,b,c)$, giving $\set{b,c} \constr d$
and $\B(b,c,d)$ and $\seg bc \cong \seg cd$.

\ind Then $d \in bc \liesin P$.

\ind Now $c \out ab$, so by theorem~2.17(vii) $c \sim_{ab,P} d$.

\ind Also $b \out ac$, so by theorem~2.17(viii) $b \simapart_{ac,P} d$.

\ind Thus $\exists d\from P\ (\set{b,c} \constr d \and c \sim_{ab,P} d \and
b \simapart_{ac,P} d)$.

This shows that $\forall P \equiv abc\ \exists d\from P\ (\set{b,c} \constr d
\and c \sim_{ab,P} d \and b \simapart_{ac,P} d)$. \qed }

\theorem 8.6.

\item{(i)} $\forall l\ \forall a \out l\ \forall P\ (l \liesin P
\and a \in P \imp \set{l,a} \constr P)$

\item{(ii)} $\forall P\ \forall^\# l,m \liesin P \ \set{l,m} \constr P$

\item{(iii)} $\forall l,m\ \forall a\ (l \meets_a m \imp \set{l,m} \constr a)$

\item{(iv)} $\forall P,Q\ \forall l\ (P \meets_l Q \imp \set{P,Q} \constr l)$

\indentedlayout{

\proof

(i)

Consider any line $l$, any point $a \out l$, and any plane $P$ such that $l
\liesin P$ and $a \in P$.

\ind By theorem~8.4(i) construct separate points $b,c \in l$ such that $\set
l \constr b,c$.

\ind Then $a \out l = bc$, so $a,b,c$ are contralinear,

\ind with $a,b,c \in P$,

\ind so $\set{l,a} \constr b,c,P$.

This shows that $\forall l\ \forall a \out l\ \forall P\ (l \liesin P \and a \in
P \imp \set{l,a} \constr P)$.

\medbreak

(ii)

Consider any plane $P$ and any separate lines $l,m \liesin P$.

\ind By theorem~8.4(i) construct separate points $a,b\from l$ such that $\set
l \constr a,b$ and separate points $c,d\from m$ such that $\set m \constr c,d$.

\ind Then $a,b,c,d \in P$,

\ind and by axiom~1.3 $c;d \out l$.

\ind If $c \out l$ then $a,b,c$ are contralinear and $\set{a,b,c} \constr
abc=P$;

\ind if $d \out l$ then $a,b,d$ are contralinear and $\set{a,b,d} \constr abd
= P$.

\ind Thus in each case $\set{a,b,c,d} \constr P$,

\ind so $\set{l,m} \constr a,b,c,d,P$.

This shows that $\forall P\ \forall^\# l,m \liesin P \ \set{l,m} \constr P$.

\medbreak

(iii)

Consider any lines $l,m$ and any point $a$ such that $l \meets_a m$.

\ind By theorem~1.19(iv) choose the plane $P$ such that $l,m \liesin P$.

\ind Then by part~(ii) $\set{l,m} \constr P$.

\ind By theorem~8.3(vi) construct a point $b$ such that $\emptyset \constr b$
and $b \out P$.

\ind Thus $b \out m$,

\ind so by theorem~1.11(i) choose the plane $Q$ such that $b \in Q$ and $m
\liesin Q$.

\ind By part~(i) $\set{m,b} \constr Q$.

\ind Since $b \out P$ but $b \in Q$ we have $P \apart Q$,

\ind so since $m \liesin P,Q$ this gives $P \meets_m Q$.

\ind Choose a point $c \in l$ such that $a \apart c$.

\ind Then since $l \meets_a m$ this gives $c \out m$,

\ind and then since $c \in l \liesin P$ this gives $c \out Q$,

\ind so $l \liesout Q$;

\ind and since $a \in l$ and $a \in m \liesin Q$ this gives $Q \meets_a l$.

\ind Thus $a = C_1(Q,l)$.

\ind Hence by construction $\set{l,m} \constr P,b,Q,a$.

This shows that $\forall l,m\ \forall a\ (l \meets_a m \imp \set{l,m} \constr
a)$.

\medbreak

(iv)

Consider any planes $P,Q$ and any line $l$ such that $P \meets_l Q$.

\ind By theorem~8.4(iii) construct contralinear points $a,b,c \from P$ such
that $\set P \constr a,b,c$.

\ind Then $a;b;c \out l$.

\ind Suppose $a \out l$.

\iind Now $ab \meets_a ac$ and $ab,ac \liesin P$.

\iind By theorem~8.5 construct a point $d \from P$ such that $\set{b,c}
\constr d$ and $c \sim_{ab,P} d$ and $b \simapart_{ac,P} d$.

\iind Then $d \out ab,ac$, so $d \apart a$,

\iind so $ad \liesin P$ and $ad \apart ab,ac$,

\iind so $ad \meets_a ab,ac$.

\iind By axiom~3.2 $ab \meets l \OR l \meets ac$ and $ad \meets l \OR l \meets
ab$ and $ad \meets l \OR l \meets ac$,

\iind so choose $m,n$ as two of the lines $ab,ac,ad$, such that $m,n
\meets l$.

\iind Then $m,n \liesin P$ and $m \meets_a n$ and $\set{a,b,c,d} \constr m,n$.

\iind Since $P \meets_l Q$ and $m,n \liesin P$ and $l \meets m,n$,
theorem~2.36(i) gives $Q \meets m,n$.

\iind Construct points $e \equiv C_1(Q,m)$ and $f \equiv C_1(Q,n)$, giving
$Q \meets_e m$ and $Q \meets_f n$.

\iind Since $a \out l$ we have $a \out Q$, so $a \apart e,f$,

\iind so since $m \meets_a n$ this gives $e \out n$, so $e \apart f$.

\iind Also $e \in m \liesin P$ and $e \in Q$, so $e \in l$,

\iind and $f \in n \liesin P$ and $f \in Q$, so $f \in l$.

\iind Thus $l = ef$.

\iind By construction $\set{P,Q} \constr a,b,c,d,m,n,e,f,l$.

\ind This shows that $a \out l \imp \set{P,Q} \constr l$.

\ind Similarly $b \out l \imp \set{P,Q} \constr l$
and $c \out l \imp \set{P,Q} \constr l$.

\ind Thus in all three cases $\set{P,Q} \constr l$.

This shows that $\forall P,Q\ \forall l\ (P \meets_l Q \imp \set{P,Q} \constr
l)$. \qed }

\theorem 8.7.

\item{(i)} $\forall l,m\ \forall a\ (a \in m \and l \parallel m \imp \set{l,a}
\constr m)$

\item{(ii)} $\forall l,m\ \forall a\ (a \in m \and l \preparallel m \imp
\set{l,a} \constr m)$

\item{(iii)} $\forall P,Q\ \forall a\ (a \in Q \and P \preparallel Q \imp
\set{P,a} \constr Q)$

\indentedlayout{

\proof

(i)

Consider any lines $l,m$ and any point $a$ such that $a \in m$ and $l \parallel
m$.

\ind By theorem~8.4(i) construct separate points $b,c\in l$ such that
$\set l \constr b,c$.

\ind Construct points $d \equiv C_2(a,b,a,b)$ and $e \equiv
C_2(d,c,d,c)$, giving $\set{a,b} \constr d$ and $\set{c,d} \constr e$ and
$\B(a,b,d)$ and $\B(d,c,e)$ and $\seg ab \cong \seg bd$ and $\seg dc \cong \seg
ce$.

\ind By theorem~4.38(i) $b$ is a midpoint of $a$ and $d$, and $c$ is a
midpoint of $d$ and $e$,

\ind so by theorem~5.31(i) $2\vec db = \vec da$ and $2\vec dc = \vec de$,

\ind so $2\vec bc = 2(\vec dc - \vec db) = 2\vec dc - 2\vec db = \vec de -
\vec da = \vec ae$,

\ind so since $\vec bc \apart \0$ theorem~3.32(xiii) gives $\vec bc \propto
2\vec bc = \vec ae$,

\ind so $a \apart e$ and $l = bc \preparallel ae$.

\ind Now $a \out l$, so $l \apart ae$,

\ind so by theorem~3.4(iv) $l \parallel ae$,

\ind so by theorem~3.3(i) $m = ae$.

\ind By construction $\set{l,a} \constr b,c,d,e,m$.

This shows that $\forall l,m\ \forall a\ (a \in m \and l \parallel m \imp
\set{l,a} \constr m)$.

\medbreak

(ii)

Consider any lines $l,m$ and any point $a$ such that $a \in m$ and $l
\preparallel m$.

\ind By theorem~8.3(iv) construct a point $d$ such that $\emptyset \constr
d$ and $d \out l$.

\ind By axiom~3.1 choose a line $n$ such that $d \in n$ and $l \parallel n$.

\ind Then by part~(i) $\set{l,d} \constr n$.

\ind By theorem~2.32 $a \out l;n$.

\ind Suppose $a \out l$.

\iind Then $l \apart m$, so by theorem~3.4(iv) $l \parallel m$.

\iind Then by part~(i) $\set{l,a} \constr m$.

\ind This shows that $a \out l \imp \set{l,a} \constr m$.

\ind Suppose $a \out n$.

\iind By theorem~3.4(ii,iii,iv) $n \preparallel m$,

\iind and since $a \out n$ we have $n \apart m$,

\iind so by theorem~3.4(iv) $n \parallel m$,

\iind so by part~(i) $\set{n,a} \constr m$.

\iind By construction $\set{l,a} \constr d,n,m$.

\ind This shows that $a \out n \imp \set{l,a} \constr m$.

\ind Thus in both cases $\set{l,a} \constr m$.

This shows that $\forall l,m\ \forall a\ (a \in m \and l \preparallel m \imp
\set{l,a} \constr m)$.

\medbreak

(iii)

Consider any planes $P,Q$ and any point $a$ such that $a \in Q$ and $P
\preparallel Q$.

\ind By theorem~8.4(iii) construct contralinear points $b,c,d \from P$ such
that $\set P \constr b,c,d$.

\ind Define lines $l \equiv bc$ and $m \equiv bd$.

\ind Then $l,m \liesin P$ and $l \meets_b m$ and $\set{b,c} \constr l$ and
$\set{b,d} \constr m$.

\ind By theorem~3.8(i) choose the lines $l',m'$ such that $a \in l',m'$ and $l
\preparallel l'$ and $m \preparallel m'$.

\ind Then by part~(ii) $\set{l,a} \constr l'$ and $\set{m,a} \constr m'$.

\ind Since $l' \preparallel l \meets m \preparallel m'$, theorem~3.4(x) gives
$l' \apart m'$.

\ind Since $l \liesin P$ and $P \preparallel Q$ theorem~3.6(vii) gives $Q
\preparallel l$,

\ind so since $l \preparallel l'$ theorem~3.6(vi) gives $Q \preparallel l'$,

\ind so since $a \in Q,l'$ theorem~3.6(ix) gives $l' \liesin Q$.

\ind Similarly $m' \liesin Q$.

\ind Hence by theorem~8.6(ii) $\set{l',m'} \constr Q$.

\ind Thus $\set{P,a} \constr b,c,d,l,m,l',m',Q$.

This shows that $\forall P,Q\ \forall a\ (a \in Q \and P \preparallel Q \imp
\set{P,a} \constr Q)$. \qed }

\theorem 8.8. $\forall^\text{cl} a,b,c\ \exists m\liesin abc\ (\set{a,b,c}
\constr m \and ab \perp m)$

\indentedlayout{

\proof

Consider any contralinear points $a,b,c$.

\ind Define the plane $P \equiv abc$ and the line $l \equiv ab$.

\ind Then $c \out l$, so $ac \meets_a l$.

\ind Construct the point $b' \equiv C_2(b,a,a,b)$, giving $\set{a,b}
\constr b'$ and $\B(b,a,b')$ and $\seg ab \cong \seg a{b'}$, so $b' \in l$.

\ind By theorem~8.5 construct a point $c' \from P$ such that $\set{b,c}
\constr c'$ and $c \sim_{lP} c'$ and $b \simapart_{ac,P} c'$.

\ind Then $c' \out l,ac$, so $a \apart c'$ and $ac' \apart l$, so $ac' \meets_a
l$.

\ind Construct points $d \equiv C_2(c,a,a,b)$ and $d' \equiv
C_2(c',a,a,b)$.

\ind Thus $\set{a,b,c} \constr d$ and $\set{a,b,c'} \constr d'$ and
$\B(c,a,d)$ and $\B(c',a,d')$ and $\seg ab \cong \seg ad,\seg a{d'}$.

\ind Then $d \in ac$ but $d \apart a$, so $d \in P$ but $d \out l$, so
$d \apart b,b'$;

\ind thus $\apart\!(a,b,d)$.

\ind Similarly $d' \in ac'$ but $d' \apart a$, so $d' \in P$ but $d' \out l$, so
$d' \apart b,b'$;

\ind thus $\apart\!(a,b',d')$.

\ind Hence by theorem~4.67(iii) $\angle abd$ and $\angle a{b'}{d'}$ are
acute.

\ind Choose a point $d''$ such that $\B(d',b',d'')$.

\ind Then by theorem~4.37(xiv) $\angle a{b'}{d''}$ is obtuse,

\ind so by theorem~4.37(iv) $\angle abd \smaller \angle a{b'}{d''}$,

\ind so by theorem~2.62(v) $\angle{b'}bd = \angle abd \smaller
\angle a{b'}{d''} = \angle b{b'}{d''}$.

\ind By theorem~2.17(viii) $d \simapart_{lP} c \sim_{lP} c' \simapart_{lP} d'
\simapart_{lP} d''$.

\ind Hence by theorem~5.3(c) $bd \meets b'd'' = b'd'$,

\ind so choose the point $e$ such that $bd \meets_e b'd'$.

\ind Then $e \in bd \liesin P$,

\ind and by theorem~8.6(iii) $\set{bd,b'd'} \constr e$.

\ind Since $d,d' \out l$ we have $bd,b'd' \apart l$, so $bd \meets_b l$ and
$b'd' \meets_{b'} l$.

\ind Since $b \apart b'$ we have $e \apart b;b'$,

\ind so in both cases $e \out l$, so $e \apart a,b,b'$.

\ind Since $\seg ab \cong \seg a{b'},\seg ad, \seg a{d'}$ theorem~5.19(i) says
that $\angle bd{b'}$ and $\angle b{d'}{b'}$ are right.

\ind Since $e \out l = bb'$, the points $b,b',e$ are contralinear.

\ind We shall find the altitudes of $\triangle b{b'}e$.

\ind We already know that $d \in be$ and $\angle bd{b'}$ is right, so $d =
\pi_{be}(b')$.

\ind Similarly $d' \in b'e$ and $\angle b{d'}{b'}$ is right, so $d' =
\pi_{b'e}(b)$.

\ind Define $e^* \equiv \pi_{bb'}(e)$.

\ind Since $e \out bb'$ this means $e \apart e^*$.

\ind By theorem~5.54 we choose the point $f$ where the altitudes
$b'd,bd',ee^*$ meet.

\ind Then $f \in b'd \liesin P$,

\ind and since $d' \out l = bb'$ we have $b' \out bd'$, so $b'd \apart bd'$, so
$b'd \meets_f bd'$,

\ind so by theorem~8.6(iii) $\set{b'd, bd'} \constr f$.

\ind Since $d,d' \out l$ we have $b'd,bd' \apart l$, so $b'd \meets_{b'} l$
and $bd' \meets_b l$.

\ind Since $b' \apart b$ we have $f \apart b';b$,

\ind so in both cases $f \out l$, so $f \apart a,b,b'$.

\ind Since $c' \out ac$ we have $ac \apart ac'$, so $ac \meets_a ac'$,

\ind so $d' \out ac$, so $d \apart d'$, so $\apart\!(b,d,d')$,

\ind so, since $\seg ab \cong \seg ad, \seg a{d'}$ axiom~4.3 gives $d' \out bd
= be$,

\ind so $e \out bd' = bf$,

\ind so $e \apart f$, so define $m \equiv ef \liesin P$.

\ind By theorem~4.70(v) $l = bb' \perp_{e^*} ee^* = m$.

\ind By construction, $\set{a,b,c} \constr b',c',d,d',e,f,m$.

\ind Thus $\exists m \liesin P\ (\set{a,b,c} \constr m \and l \perp m)$.

This shows that $\forall^\text{cl} a,b,c\ \exists m\liesin abc\ (\set{a,b,c}
\constr m \and ab \perp m)$. \qed }

\theorem 8.9.

\item{(i)} $\forall P\ \forall l,m \liesin P\ \forall a\ (l \perp_a m \imp
\set{P,l,a} \constr m)$

\item{(ii)} $\forall P\ \forall l\ \forall a\ (P \perp_a l \imp
\set{l,a} \constr P)$

\item{(iii)} $\forall P\ \forall l\ \forall a\ (P \perp_a l \imp \set{P,a}
\constr l)$

\indentedlayout{

\proof

(i)

Consider any plane $P$, any lines $l,m \liesin P$, and any point $a$, such that
$l \perp_a m$.

\ind By theorem~8.4(v) construct a point $d\in P$ such that $d \out l$ and
$\set P \constr d$.

\ind By theorem~8.4(i) construct separate points $b,c \from l$ such that
$\set l \constr b,c$.

\ind Then $b,c,d$ are contralinear and $P = bcd$.

\ind By theorem~8.8 construct a line $n \liesin P$ such that $\set{b,c,d}
\constr n$ and $l \perp n$.

\ind Since $l \perp m,n$ theorem~5.9(ii) gives $m \preparallel n$,

\ind so by theorem~8.7(ii) $\set{n,a} \constr m$.

\ind Thus $\set{P,l,a} \constr d,b,c,n,m$.

This shows that $\forall P\ \forall l,m \liesin P\ \forall a\ (l \perp_a m \imp
\set{P,l,a} \constr m)$.

\medbreak

(ii)

Consider any plane $P$, any line $l$, and any point $a$, such that $P \perp_a
l$.

\ind By theorem~8.3(iv) construct a point $b$ such that $\emptyset \constr b$
and $b \out l$.

\ind By theorem~1.11(i) choose the plane $Q$ such that $b \in Q$ and $l \liesin
Q$.

\ind Then by theorem~8.6(i) $\set{l,b} \constr Q$.

\ind By theorem~4.44(i) choose the line $m \liesin Q$ such that $l \perp_a m$.

\ind Then by part~(i) $\set{Q,l,a} \constr m$.

\ind By theorem~8.3(vi) construct a point $c$ such that $\emptyset \constr c$
and $c \out Q$.

\ind Then $c \out l$, so by theorem~1.11(i) choose the plane $R$ such that
$c \in R$ and $l \liesin R$.

\ind By theorem~8.6(i) $\set{l,c} \constr R$.

\ind By theorem~4.44(i) choose the line $n \liesin R$ such that $l \perp_a n$.

\ind Then by part~(i) $\set{R,l,a} \constr n$.

\ind Since $c \out Q$ and $c \in R$, $Q \apart R$, so $Q \meets_l R$.

\ind Choose a point $d \in m$ such that $a \apart d$.

\ind Then $d \out l$ and $d \in m \liesin Q$, so $d \out R$, so $d \out n$, so
$m \apart n$, so $m \meets_a n$.

\ind Since $P \perp_a l$ and $l \perp_a m,n$ theorem~4.55(i) gives $m,n \liesin
P$.

\ind Then by theorem~8.6(ii) $\set{m,n} \constr P$.

\ind By construction $\set{l,a} \constr b,Q,m,c,R,n,P$.

This shows that $\forall P\ \forall l\ \forall a\ (P \perp_a l \imp \set{l,a}
\constr P)$.

\medbreak

(iii)

Consider any plane $P$, any line $l$, and any point $a$, such that $P \perp_a
l$.

\ind By theorem~8.4(iv) construct a point $c \from P$ such that $c \apart a$
and $\set P \constr c$.

\ind Construct the line $m \equiv ac \liesin P$.

\ind By theorem~4.50(ii) choose the plane $Q$ such that $Q \perp_a m$.

\ind Then by part~(ii) $\set{m,a} \constr Q$.

\ind By theorem~4.44(i) choose the line $n \liesin P$ such that $m \perp_a n$.

\ind Then by part~(i) $\set{P,m,a} \constr n$.

\ind Since $Q,n \perp_a m$ theorem~4.55(i) gives $n \liesin Q$.

\ind Since $P \perp_a l$ and $a \in m \liesin P$ theorem~4.49(iv) gives
$m \perp_a l$,

\ind so since $Q \perp_a m$ theorem~4.55(i) gives $l \liesin Q$.

\ind Since $P \perp_a l$ and $a \in n \liesin P$ theorem~4.49(iv) gives $n
\perp_a l$.

\ind Hence by part~(i) $\set{Q,n,a} \constr l$.

\ind Then $\set{P,a} \constr c,m,Q,n,l$.

This shows that $\forall P\ \forall l\ \forall a\ (P \perp_a l \imp \set{P,a}
\constr l)$. \qed }

\theorem 8.10.

\item{(i)} $\forall P\ \forall l,m \liesin P\ \forall a,a^*\ (a \in m \and l
\perp_{a^*} m \imp \set{P,l,a} \constr m,a^*)$

\item{(ii)} $\forall P\ \forall l\ \forall a,a^*\ (a \in P \and P
\perp_{a^*} l \imp \set{l,a} \constr P,a^*)$

\item{(iii)} $\forall P\ \forall l\ \forall a,a^*\ (a \in l \and P
\perp_{a^*} l \imp \set{P,a} \constr l,a^*)$

\medskip\f
(Part~(ii) shows that $\forall l\ \forall a\ \set{l,a} \constr \pi_l(a)$.
Part~(iii) shows that $\forall P\ \forall a\ \set{P,a} \constr \pi_P(a)$.)

\indentedlayout{

\proof

(i)

Consider any plane $P$, any lines $l,m \liesin P$, and any points $a,a^*$, such
that $a \in m$ and $l \perp_{a^*} m$.

\ind By theorem~8.4(v) construct a point $d \from P$ such that $d \out l$
and $\set P \constr d$.

\ind By theorem~8.4(i) construct separate points $b,c \in l$ such that $\set
l \constr b,c$.

\ind Then $b,c,d$ are contralinear and $bcd = P$.

\ind By theorem~8.8 construct a line $n \liesin P$ such that $\set{b,c,d}
\constr n$ and $l \perp n$.

\ind By theorem~5.9(ii) $m \preparallel n$,

\ind so by theorem~8.7(ii) $\set{n,a} \constr m$.

\ind By theorem~4.41(ii) $l \meets_{a^*} m$,

\ind so by theorem~8.6(iii) $\set{l,m} \constr a^*$.

\ind By construction $\set{P,l,a} \constr d,b,c,n,m,a^*$.

This shows that $\forall P\ \forall l,m \liesin P\ \forall a,a^*\ (a \in m \and
l \perp_{a^*} m \imp \set{P,l,a} \constr m,a^*)$.

\medbreak

(ii)

Consider any plane $P$, any line $l$, and any points $a,a^*$, such that $a \in
P$ and $P \perp_{a^*} l$.

\ind By theorem~8.4(i) construct a point $b \in l$ such that $\set l \constr
b$.

\ind By theorem~4.50(ii) choose the plane $Q$ such that $Q \perp_b l$.

\ind Then by theorem~8.9(ii) $\set{l,b} \constr Q$.

\ind By theorem~3.8(ii) choose the plane $P$ such that $a \in P$ and $P
\preparallel Q$.

\ind Then by theorem~8.7(iii) $\set{Q,a} \constr P$.

\ind By theorem~4.49(ii) $P \meets_{a^*} l$,

\ind so $a^* = C_1(P,l)$.

\ind By construction $\set{l,a} \constr b,Q,P,a^*$.

This shows that $\forall P\ \forall l\ \forall a,a^*\ (a \in P \and P
\perp_{a^*} l \imp \set{l,a} \constr P,a^*)$.

\medbreak

(iii)

Consider any plane $P$, any line $l$, and any points $a,a^*$, such that $a \in
l$ and $P \perp_{a^*} l$.

\ind By theorem~8.4(iii) construct a point $b \in P$ such that $\set P
\constr b$.

\ind By theorem~4.53 choose the line $m$ such that $P \perp_b m$.

\ind Then by theorem~8.9(iii) $\set{P,b} \constr m$.

\ind By theorem~3.8(i) choose the line $l$ such that $a \in l$ and $l
\preparallel m$.

\ind Then by theorem~8.7(ii) $\set{m,a} \constr l$.

\ind By theorem~4.49(ii) $P \meets_{a^*} l$,

\ind so $a^* = C_1(P,l)$.

\ind By construction $\set{P,a} \constr b,m,l,a^*$.

This shows that $\forall P\ \forall l\ \forall a,a^*\ (a \in l \and P
\perp_{a^*} l \imp \set{P,a} \constr l,a^*)$. \qed }

\theorem 8.11. $\forall^\# a,b \ \forall^\# a',b'\ (\C ab \imp \forall c,c'\
(T_{ab}^{a'b'}(c,c') \imp \set{a,b,a',b',c} \constr c'))$

\smallskip\f
(This uses the relation $T_{ab}^{a'b'}$, defined in \S4.7, which transports the
points of a line $ab$ isometrically to the points of a line $a'b'$, with $a$
mapping to $a'$ and $b$ to $b'$.)

\indentedlayout{

\proof

Consider any separate points $a,b$ and any separate points $a',b'$ such that $\C
ab$, and any points $c,c'$ such that $T_{ab}^{a'b'}(c,c')$.

\ind By definition $c \in ab$ and $c' \in a'b'$ and $\C ac$ and $\C bc$.

\ind By theorem~2.23(ix) $c \sim_a b \OR c \sim_b a$.

\ind Suppose $c \sim_a b$.

\iind Construct the point $d' \equiv C_2(b',a',b',a')$, giving $\B(d',a',b')$
and $\seg{b'}{a'} \cong \seg{a'}{d'}$.

\iind Then $d' \in a'b'$,

\iind so by theorem~4.83(iii,v) choose the point $d$ such that
$T_{ab}^{a'b'}(d,d')$.

\iind By theorem~4.83(ix) $\B(d,a,b)$,

\iind so $d \simapart_{a,ab} b \sim_{a,ab} c$,

\iind i.e., $\B(d,a,c)$,

\iind so by theorem~4.49(ix) $\B(d',a',c')$,

\iind so $c' = C_2(d',a',a,c)$.

\iind Thus $\set{a,a',b',c} \constr d', c'$.

\ind This shows that $c \sim_a b \imp \set{a,a',b',c} \constr c'$.

\ind Similarly $c \sim_b a \imp \set{b,a',b',c} \constr c'$.

\ind Thus in both cases $\set{a,b,a',b',c} \constr c'$.

This shows that $\forall^\# a,b \ \forall^\# a',b'\ (\C ab \imp \forall c,c'\
(T_{ab}^{a'b'}(c,c') \imp \set{a,b,a',b',c} \constr c'))$. \qed }

\theorem 8.12.

\item{(i)} $\forall^\# a,b\ \forall a',b'\ (\C ab \imp \set{a,b,a',a'b'}
\constr b')$

\item{(ii)} $\forall^\text{cl} a,b,c\ \forall a',b',c'\ (\triangle abc \cong
\triangle{a'}{b'}{c'} \imp \set{a,b,c,a',a'b',a'b'c'} \constr b',c')$

\indentedlayout{

\proof

(i)

Consider any separate points $a,b$ and any points $a',b'$ such that $\C ab$.

\ind By theorem~4.4(v) (positive line segments) $a' \apart b'$,

\ind so define the line $l' \equiv a'b'$.

\ind By theorem~8.4(ii) construct a point $c' \in l'$ such that $c' \apart a'$
and $\set{l'} \constr c'$.

\ind Construct points $b_1' \equiv C_2(c',a',a,b)$ and $b_2' \equiv
C_2(b_1',a',a,b)$, giving $\B(c',a',b_1')$ and $\B(b_1',a',b_2')$ and $\seg ab
\cong \seg{a'}{b_1'},\seg{a'}{b_2'}$.

\ind Then $b_1',b_2' \in l'$, so $b_1' \simapart_{a'l'} b_2'$,

\ind so by theorem~2.20(iv) $b' \sim_{a'l'} b_1' \OR b' \sim_{a'l'} b_2'$,

\ind so $b' \sim_{a'} b_1' \OR b' \sim_{a'} b_2'$,

\ind so by theorem~4.3(iv) $b' = b_1' \OR b' = b_2'$.

\ind By construction $\set{a,b,a',l'} \constr c',b_1',b_2',b'$.

This shows that $\forall^\# a,b\ \forall a',b'\ (\C ab \imp \set{a,b,a',a'b'}
\constr b')$.

\medbreak

(ii)

Consider any contralinear points $a,b,c$ and any points $a',b',c'$ such that
$\triangle abc \cong \triangle{a'}{b'}{c'}$.

\ind By theorem~4.16 the points $a',b',c'$ are contralinear,

\ind so define the plane $P' \equiv a'b'c'$ and the line $l' \equiv a'b'$.

\ind Then $c' \out l'$ and by part~(i) $\set{a,b,a',l'} \constr b'$.

\ind Define the projection $d \equiv \pi_{ab}(c)$,

\ind giving by theorem~8.10(ii) $\set{ab,c} \constr d$.

\ind Since $c \out ab$ this gives $c \apart d$ and $ab \perp_d cd$.

\ind By theorem~4.83(v) choose the point $d'$ such that $T_{ab}^{a'b'}(d,d')$.

\ind Then $d' \in l'$ and $\C ad$ and $\C bd$,

\ind and by theorem~8.11 $\set{a,b,a',b',d} \constr d'$.

\ind By theorem~4.44(i) construct the line $m' \liesin P'$ such that
$l' \perp_{d'} m'$.

\ind Then by theorem~8.9(i) $\set{P',l',d'} \constr m'$.

\ind By theorem~8.4(ii) construct a point $e' \in m'$ such that $e' \apart d'$
and $\set{m'} \constr e'$.

\ind Construct the points $c_1' \equiv C_2(e',d',d,c)$ and $c_2' \equiv
C_2(c_1',d',d,c)$,

\ind giving $\B(e',d',c_1')$ and $\B(c_1',d',c_2')$ and
$\seg dc \cong \seg{d'}{c_1'},\seg{d'}{c_2'}$.

\ind Then $c_1',c_2' \in m' \liesin P'$,

\ind and $l' \meets_{d'} m'$, so $c_1',c_2' \out l'$, so $c_1'
\simapart_{l'P'} c_2'$,

\ind so by theorem~2.17(iv) $c' \sim_{l'P'} c_1' \OR c' \sim_{l'P'} c_2'$,

\ind and by theorem~4.48(vi) $\seg ac \cong \seg{a'}{c_1'}, \seg{a'}{c_2'}$
and $\seg bc \cong \seg{b'}{c_1'},\seg{b'}{c_2'}$.

\ind Thus by theorem~4.15(iv) $c' = c_1' \OR c' = c_2'$.

\ind By construction $\set{a,b,c,a',l',P'} \constr
b',ab,d,d',m',e',c_1',c_2',c'$.

This shows that $\forall^\text{cl} a,b,c\ \forall a',b',c'\ (\triangle abc \cong
\triangle{a'}{b'}{c'} \imp \set{a,b,c,a',a'b',a'b'c'} \constr b',c')$. \qed }

\theorem 8.13.

\item{(i)} $\forall a,b,c,d\ (\vec ab =_1 \vec cd \imp \set{a,b,c} \constr
d)$

\item{(ii)} $\forall a,b,c,d\ (\vec ab =_2 \vec cd \imp \set{a,b,c} \constr
d)$

\item{(iii)} $\forall a,b,c,d\ (\vec ab = \vec cd \imp \set{a,b,c} \constr
d)$

\item{(iv)} $\forall a,b,c,d,e,f\ (\vec ab + \vec cd = \vec ef \imp
\set{a,b,c,d,e} \constr f)$

\indentedlayout{

\proof

(i)

Consider any points $a,b,c,d$ such that $\vec ab =_1 \vec cd$.

\ind Then $a,d \apart b,c$ and $ab \parallel cd$ and $ac \parallel bd$,

\ind so by theorem~8.7(i) $\set{ab,c} \constr cd$ and $\set{ac,b} \constr
bd$.

\ind Also $c \out bd$, so $cd \apart bd$,

\ind so $cd \meets_d bd$,

\ind so by theorem~8.6(iii) $\set{cd,bd} \constr d$.

\ind Thus by construction $\set{a,b,c} \constr ab,ac,cd,bd,d$.

This shows that $\forall a,b,c,d\ (\vec ab =_1 \vec cd \imp \set{a,b,c} \constr
d)$.

\medbreak

(ii)

Consider any points $a,b,c,d$ such that $\vec ab =_2 \vec cd$.

\ind By theorem~3.24(vii) $a \apart b$ and $c \apart d$,

\ind so by theorem~8.3(v) construct a point $e$ such that $\emptyset \constr
e$ and $e \out ab,cd$.

\ind By theorem~3.23(i) choose the point $f$ such that $\vec ab =_1 \vec ef$.

\ind Then $e \apart f$ and by part~(i) $\set{a,b,e} \constr f$.

\ind By theorem~3.24(viii) $\vec ab =_2 \vec ef$,

\ind so by theorem~3.24(v,vi) $\vec ef =_2 \vec cd$.

\ind Since $e \out cd$ we have $ef \apart cd$,

\ind so by theorem~3.24(viii) $\vec ef =_1 \vec cd$,

\ind so by part~(i) $\set{e,f,c} \constr d$.

\ind Thus $\set{a,b,c} \constr e,f,d$.

This shows that $\forall a,b,c,d\ (\vec ab =_2 \vec cd \imp \set{a,b,c} \constr
d)$.

\medbreak

(iii)

Consider any points $a,b,c,d$ such that $\vec ab = \vec cd$.

\ind By theorem~8.3(iii) choose a point $e$ such that $\emptyset \constr e$ and
$a,b \apart e$.

\ind By theorem~3.24(i) choose the point $f$ such that $\vec ae =_2 \vec cf$.

\ind Then by theorem~3.25(x) $\vec ae = \vec cf$,

\ind so $\vec eb = \vec ab - \vec ae = \vec cd - \vec cf = \vec fd$,

\ind so by theorem~3.25(x) $\vec eb =_2 \vec fd$.

\ind By part~(ii) $\set{a,e,c} \constr f$ and $\set{e,b,f} \constr d$,

\ind so $\set{a,b,c} \constr e,f,d$.

This shows that $\forall a,b,c,d\ (\vec ab = \vec cd \imp \set{a,b,c} \constr
d)$.

\medbreak

(iv)

Consider any points $a,b,c,d,e,f$ such that $\vec ab + \vec cd = \vec ef$.

\ind By theorem~3.25(i) choose the point $g$ such that $\vec cd = \vec bg$.

\ind Then $\vec ab + \vec cd \equiv \vec ag$.

\ind By part~(iii) $\set{c,d,b} \constr g$ and $\set{a,g,e} \constr f$.

\ind Thus $\set{a,b,c,d,e} \constr g,f$.

This shows that $\forall a,b,c,d,e,f\ (\vec ab + \vec cd = \vec ef \imp
\set{a,b,c,d,e} \constr f)$. \qed }

\theorem 8.14.

\item{(i)} $\forall o,a,b,c,d\ (\propA{\vec oa}{\vec ob}{\vec oc}{\vec od} \imp
\set{o,a,b,c} \constr d)$

\item{(ii)} $\forall o,a,b,c,d\ (\propB{\vec oa}{\vec ob}{\vec oc}{\vec od}
\imp \set{o,a,b,c} \constr d )$

\indentedlayout{

\proof

(i)

Consider any points $o,a,b,c,d$ such that $\propA{\vec oa}{\vec ob}{\vec
oc}{\vec od}$.

\ind By theorem~3.33(ii) $\vec oa,\vec ob,\vec oc,\vec od \apart \0$, so $o
\apart a,b,c,d$.

\ind Also $\vec oa \propto \vec ob$ and $\vec oc \propto \vec od$, so $oa =
ob$ and $oc = od$.

\ind Also $\vec oa \propapart \vec oc$, so $o,a,c$ are contralinear.

\ind Moreover $\vec ac = \vec oc - \vec oa \propto \vec od - \vec ob = \vec bd$,

\ind so $b \apart d$ and $ac \preparallel bd$,

\ind so by theorem~8.7(ii) $\set{ac,b} \constr bd$.

\ind Now $c \out oa = ob$, so $b \out oc = od$, so $bd \apart od$,

\ind so $bd \meets_d od = oc$,

\ind so by theorem~8.6(iii) $\set{bd,oc} \constr d$.

\ind By construction $\set{o,a,b,c} \constr ac,bd,oc,d$.

This shows that $\forall o,a,b,c,d\ (\propA{\vec oa}{\vec ob}{\vec oc}{\vec od}
\imp \set{o,a,b,c} \constr d)$.

\medbreak

(ii)

Consider any points $o,a,b,c,d$ such that $\propB{\vec oa}{\vec ob}{\vec
oc}{\vec od}$.

\ind By theorem~3.35(ii) $\vec oa \propto \vec ob$.

\ind By theorem~3.35(ii) $\vec oa,\vec ob,\vec oc,\vec od \apart \0$, so $o
\apart a,b,c,d$.

\ind By theorem~8.3(v) construct a point $e$ such that $\emptyset \constr e$
and $e \out oa,oc$.

\ind Then $o \apart e$ and $\vec oe \propapart \vec oa,\vec oc$.

\ind By theorem~3.33(i) choose the vector $\z$ such that
$\propA{\vec oa}{\vec ob}{\vec oe}\z$.

\ind By theorem~3.25(i) choose the point $f$ such that $\z = \vec of$.

\ind By theorem~3.35(xii) $\propB{\vec oa}{\vec ob}{\vec oe}{\vec of}$,

\ind so by theorem~3.35(x,xi) $\propB{\vec oe}{\vec of}{\vec oc}{\vec od}$,

\ind so by theorem~3.35(xii) $\propA{\vec oe}{\vec of}{\vec oc}{\vec od}$.

\ind By part~(i) $\set{o,a,b,e} \constr f$ and $\set{o,e,f,c} \constr d$,

\ind so $\set{o,a,b,c} \constr e,f,d$.

This shows that $\forall o,a,b,c,d\ (\propB{\vec oa}{\vec ob}{\vec oc}{\vec od}
\imp \set{o,a,b,c} \constr d)$. \qed }

\theorem 8.15. $\forall a,b,c\ (\B(a,b,c) \and \seg ab \cong \seg bc \imp
\set{a,c} \constr b)$

\indentedlayout{

\proof

Consider any points $a,b,c$ such that $\B(a,b,c)$ and $\seg ab \cong \seg bc$.

\ind By theorem~8.3(iv) construct a point $e$ such that $\emptyset \constr e$
and $e \out ac$.

\ind Then $e \apart a$,

\ind so construct the point $d \equiv C_2(a,e,a,e)$, giving $\B(a,e,d)$ and
$\seg ae \cong \seg ed$.

\ind Note that $c \out ae = ad$, so $c \apart d$.

\ind By theorem~4.38(ii) choose the midpoint $f$ of $c$ and $d$.

\ind By theorem~4.38(i) $b$ is a midpoint of $a$ and $c$, and $e$ is a
midpoint of $a$ and $d$.

\ind By theorem~5.31(i) $2\vec ab = \vec ac$ and $2\vec ed = 2\vec ae = \vec ad$
and $2\vec fd = 2\vec cf = \vec cd$,

\ind so $2\vec ab = \vec ac = \vec ad - \vec cd = 2\vec ed - 2\vec fd = 2(\vec
ed - \vec fd) = 2\vec ef$,

\ind so by theorem~3.29(vii) $\vec ef = \vec ab$,

\ind so by theorem~8.13(iii) $\set{e,f,a} \constr b$.

\ind Also $\vec ef = \vec ab \apart \0$,

\ind so by theorem~3.32(vii) $\vec ef \propto \vec ab$,

\ind so $e \apart f$ and $ef \preparallel ab = ac$.

\ind so by theorem~8.7(ii) $\set{ac,e} \constr ef$.

\ind Since $c \out ae = de$ we have $e \out cd$, so $cd \apart ef$,

\ind so $cd \meets_f ef$,

\ind so by theorem~8.6(iii) $\set{cd,ef} \constr f$.

\ind Thus by construction $\set{a,c} \constr ac,e,d,cd,ef,f,b$.

This shows that $\forall a,b,c\ (\B(a,b,c) \and \seg ab \cong \seg bc \imp
\set{a,c} \constr b)$. \qed }

\defn A set $S \subseteq \PLP$ is \i{closed under $\constr$} iff $\forall
u:\PLP\ (S \constr u \imp u:S)$.

\theorem 8.16. For any set $S \subseteq \PLP$ closed under $\constr$,
$(S \cap \P, S \cap \L, S \cap \Pl, \out', \B', \shorter')$ is a full Euclidean
incidence-order-congruence subgeometry of $\G$, where $\out', \B', \shorter'$
are the restrictions of $\out, \B, \shorter$ to $S \cap \P,S \cap \L,S \cap
\Pl$.

\indentedlayout{

\def\claim#1#2{$\underline{\text{Claim #1: #2.}}$}

\proof

Consider any set $S \subseteq \PLP$ closed under $\constr$.

\ind Define $\P' \equiv S \cap \P$ and $\L' \equiv S \cap \L$ and $\Pl' \equiv
S \cap \Pl$.

\ind For any geometric formula $A$, $A^S$ is the formula relativised to
$S$, i.e., all point quantifiers are restricted to $\P'$, all line quantifiers
to $\L'$, and all plane quantifiers to $\Pl'$. (We may omit the primes in
$\out',\B',\shorter'$ since they are just restrictions of $\out,\B,\shorter$.)

\ind We shall need to prove that certain geometric relations are absolute,
i.e., that they hold when relativised to $S$ iff they hold unrelativised.

\medbreak

\ind \claim1{$\forall a,b,c:\P'\ ((\forall l\ a;b;c \out l)^S \iff
\forall l\ a;b;c \out l)$}

\ind Consider any points $a,b,c:\P'$.

\iind Suppose $(\forall l\ a;b;c \out l)^S$.

\iiind This means $\forall l:\L'\ a;b;c \out l$.

\iiind By theorem~8.3(ii) construct a point $d$ such that $\emptyset \constr
d$ and $a \apart d$.

\iiind Then $\set a \constr d,ad$,

\iiind so $S \constr ad$, so $ad: \L'$,

\iiind so $a;b;c \out ad$,

\iiind so in fact $b;c \out ad$,

\iiind so $b;c \apart a$.

\iiind Suppose $b \apart a$.

\iiiind Now $\set{a,b} \constr ab$,

\iiiind so $S \constr ab$, so $ab: \L'$,

\iiiind so $a;b;c \out ab$,

\iiiind so in fact $c \out ab$,

\iiiind so $a,b,c$ are contralinear,

\iiiind so $\forall l\ a;b;c \out l$.

\iiind This shows that $b \apart a \imp \forall l\ a;b;c \out l$.

\iiind Similarly $c \apart a \imp \forall l\ a;b;c \out l$.

\iiind Thus in either case $\forall l\ a;b;c \out l$.

\iind This shows that $(\forall l\ a;b;c \out l)^S \imp
\forall l\ a;b;c \out l$.

\iind The converse is immediate.

\ind This shows that $\forall a,b,c:\P'\ ((\forall l\ a;b;c \out l)^S
\iff \forall l\ a;b;c \out l)$, as claimed.

\medbreak

\def\ax#1{$(\text{axiom}~#1)^S$}

\ind \claim2{$(\P',\L',\Pl',\out')$ is an incidence geometry}

\ind It is immediate that \ax{1.1}, \ax{1.3}, \ax{1.6}, \ax{1.9} hold, using
claim~1.

\smallbreak

\ind Consider any separate $a,b:\P'$.

\iind Then $\set{a,b} \constr ab$,

\iind so $S \constr ab$, so $ab:\L'$,

\iind so $\exists l:\L'\ a,b \in l$.

\ind This shows that $\forall^\# a,b:\P'\ \exists l:\L'\ a,b \in l$, i.e.,
\ax{1.2}.

\smallbreak

\ind Consider any line $l:\L'$.

\iind By theorem~8.4(i) construct separate points $a,b \in l$ such that $\set
l \constr a,b$.

\iind Then $S \constr a,b$, so $a,b:\P'$.

\iind Thus $\exists^\# a,b:\P'\ a,b \in l$.

\ind This shows that $\forall l:\L'\ \exists^\# a,b:\P'\ a,b \in l$, i.e.,
\ax{1.4}.

\ind Consider any points $a,b,c:\P'$ such that $(\forall l\ a;b;c \out
l)^S$.

\iind By claim~1, $\forall l\ a;b;c \out l$, i.e., $a,b,c$ are contralinear,

\iind so there is a plane $abc$, with $a,b,c \in abc$.

\iind Now $\set{a,b,c} \constr abc$,

\iind so $S \constr abc$, so $abc:\Pl'$,

\iind so $\exists P:\Pl'\ a,b,c \in P$.

\ind This shows that $\forall a,b,c:\P'\ ((\forall l\ a;b;c \out
l)^S \imp \exists P:\Pl'\ a,b,c \in P)$, i.e., \ax{1.5}.

\smallbreak

\ind Consider any plane $P:\Pl'$.

\iind By theorem~8.4(iii) construct contralinear points $a,b,c\from P$ such
that $\set P \constr a,b,c$.

\iind Then $S \constr a,b,c$, so $a,b,c:\P'$.

\iind Since $a,b,c$ are contralinear, claim~1 gives $(\forall l\ a;b;c \out
l)^S$.

\iind Thus $\exists a,b,c:\P'\ (a,b,c \in P \and (\forall l\ a;b;c \out
l)^S)$.

\ind This shows that $\forall P:\Pl'\ \exists a,b,c:\P'\ (a,b,c \in P \and
(\forall l\ a;b;c \out l)^S)$, i.e., \ax{1.7}.

\smallbreak

\ind Consider any separate planes $P,Q:\Pl'$ and any point $a:\P'$ such
that $a \in P,Q$.

\iind Then $P \meets Q$,

\iind so choose the line $l$ such that $P \meets_l Q$.

\iind Then by theorem~8.6(iv) $\set{P,Q} \constr l$.

\iind By theorem~8.4(ii) construct a point $b\in l$ such that $b \apart a$
and $\set l \constr b$.

\iind Then $b \in P,Q$,

\iind and $\set{P,Q} \constr b$,

\iind so $S \constr b$, so $b:\P'$.

\iind Thus $\exists b:\P'\ (b \apart a \and b \in P,Q)$.

\ind This shows that $\forall^\# P,Q:\Pl'\ \forall a:\P'\ (a \in P,Q \imp
\exists b:\P'\ (b \apart a \and b \in P,Q))$, i.e, \ax{1.8}.

\smallskip

\ind Recall the chosen orthonormal coordinate frame $(a_0,b_1,b_2,b_3)$.

\ind The points $a_0,b_1,b_2$ are contralinear,

\ind so, by claim~1, $(\forall l\ a_0;b_1;b_2 \out l)^S$.

\ind Also $\emptyset \constr a_0,b_1,b_2$,

\ind so $S \constr a_0,b_1,b_2$, so $a_0,b_1,b_2:\P'$.

\ind Thus $\exists a,b,c:\P'\ (\forall l\ a;b;c \out l)^S$, i.e, \ax{1.10}.

\smallskip

\ind Also the points $a_0,b_1,b_2,b_3$ are contraplanar,

\ind i.e., $\forall P\ a_0;b_1;b_2;b_3 \out P$,

\ind so $\forall P:\Pl'\ a_0;b_1;b_2;b_3 \out P$.

\ind As before $\emptyset \constr a_0,b_1,b_2,b_3$,

\ind so $S \constr a_0,b_1,b_2,b_3$, so $a_0,b_1,b_2,b_3:\P'$.

\ind Thus $\exists a,b,c,d:\P'\ \forall P:\Pl'\ a;b;c;d \out P$,
i.e., \ax{1.11}.

\smallbreak

\ind This completes the proof that $(\P',\L',\Pl',\out')$ is an incidence
geometry.

\ind It follows that we may apply all the theorems and definitions of incidence
geometry to $(\P',\L',\Pl',\out')$.

\ind In particular, relations of incidence geometry such as $l \liesin P$ and $l
\meets m$, which are defined in several equivalent ways, are well-defined when
relativised to $S$. Thus we may write $(l \liesin P)^S$ and $(l \meets m)^S$
without ambiguity.

\ind Also, by theorem~7.21, the inclusion function
$i:(\P',\L',\Pl',\out') \to \igeom{}$ is a monomorphism of incidence geometries.
We use this in the following claims.

\medbreak

\ind \claim3{$\forall l:\L'\ \forall P:\Pl'\ ((l \liesin P)^S \iff l
\liesin P)$}

\ind This is given by theorem~7.8(i).

\medbreak

\ind \claim4{$\forall l,m:\L'\ ((l \meets m)^S \iff l \meets m)$}

\ind Consider any lines $l,m:\L'$.

\iind Suppose $(l \meets m)^S$.

\iiind This means $l \apart m \and \exists a:\P'\ a \in l,m$,

\iiind which immediately implies $l \apart m \and \exists a\ a \in l,m$,
i.e., $l \meets m$.

\iind This shows that $(l \meets m)^S \imp l \meets m$.

\iind Conversely suppose $l \meets m$.

\iiind Choose the point $a$ such that $l \meets_a m$.

\iiind By theorem~8.6(iii) $\set{l,m} \constr a$,

\iiind so $S \constr a$, so $a:\P'$,

\iiind so $l \apart m$ and $\exists a:\P'\ a \in l,m$, i.e.,
$(l \meets m)^S$.

\iind This shows that $l \meets m \imp (l \meets m)^S$.

\ind This shows that $\forall l,m:\L'\ ((l \meets m)^S \iff l \meets
m)$, as claimed.

\medbreak

\ind \claim5{$\forall a,b,c,d:\P'\ ((a,b,c,d \cp)^S \iff a,b,c,d \cl)$}

\ind This is given by theorem~7.7(v).

\medbreak

\ind \claim6{$(\P',\L',\Pl',\out',\B')$ is an incidence-order geometry}

\ind We must verify that the axioms~2.1--2.9 hold in $(\P', \L', \Pl', \out',
\B')$.

\ind It is immediate that \ax{2.1}, \ax{2.3}, \ax{2.6}, \ax{2.7} and \ax{2.9}
hold.

\smallbreak

\ind Consider any points $a,b,c:\P'$ such that $\B(a,b,c)$.

\iind Then $a \apart b$,

\iind so $\set{a,b} \constr ab$,

\iind so $S \constr ab$, so $ab:\L'$,

\iind with $a,b,c \in ab$.

\iind Thus $\exists l:\L'\ a,b,c \in l$.

\ind This shows that $\forall a,b,c:\P'\ (\B(a,b,c) \imp
\exists l:\L'\ a,b,c \in l)$, i.e., \ax{2.2}.

\smallbreak

\ind Consider any separate points $a,c:\P'$.

\iind By theorem~4.38(ii) choose the midpoint $b$ of $a$ and $c$.

\iind Then $\seg ab \cong \seg cb$ and by theorem~4.38(i) $\B(a,b,c)$,

\iind so by theorem~8.15 $\set{a,c} \constr b$,

\iind so $S \constr b$, so $b:\P'$.

\iind Thus $\exists b:\P'\ \B(a,b,c)$.

\ind This shows that $\forall^\# a,c:\P'\ \exists b:\P'\ \B(a,b,c)$, i.e.,
\ax{2.4}.

\smallbreak

\ind Consider any separate points $a,b:\P'$.

\iind Construct the point $c \equiv C_2(a,b,a,b)$.

\iind Then $\B(a,b,c)$,

\iind and $\set{a,b} \constr c$,

\iind so $S \constr c$, so $c:\P'$.

\iind Thus $\exists c:\P'\ \B(a,b,c)$.

\ind This shows that $\forall^\# a,b:\P'\ \exists c:\P'\ \B(a,b,c)$, i.e.,
\ax{2.5}.

\smallbreak

\ind Consider any plane $P:\Pl'$ and any points $a,b,c:\P'$ such that
$a,b,c \out P$ and $\exists d:\P'\ (d \in P \and \B(a,d,b))$.

\iind By axiom~2.8, $\exists e\from P\ \B(a,e,c) \OR \exists f\from P\
\B(c,f,b)$.

\iind Suppose $\exists e\from P\ \B(a,e,c)$.

\iiind Choose such a point $e$.

\iiind Then $a \apart c$ and $ac \liesout P$, so $P \meets_e ac$.

\iiind so $e = C_1(P,ac)$,

\iiind so $\set{P,a,c} \constr ac,e$,

\iiind so $S \constr e$, so $e:\P'$.

\iiind Thus $\exists e:\P'\ (e \in P \and \B(a,e,c))$.

\iind This shows that $\exists e\from P\ \B(a,e,c) \imp \exists e:\P'\ (e \in
P \and \B(a,e,c))$.

\iind Similarly $\exists f\from P\ \B(c,f,b) \imp \exists f:\P'\ (f \in P
\and \B(c,f,b))$.

\iind Thus $\exists e:\P'\ (e \in P \and \B(a,e,c)) \OR \exists f:\P'\ (f
\in P \and \B(c,f,b))$.

\ind This shows that $\forall P:\Pl'\ \forall a,b,c:\P'\ (a,b,c \out P \and
\exists d:\P'\ (d \in P \and \B(a,d,b)) \imp \exists e:\P'\ (e \in P \and
\B(a,e,c)) \OR \exists f:\P'\ (f \in P \and \B(c,f,b)))$, i.e., \ax{2.8}.

\smallbreak

\ind This completes the proof that $(\P',\L',\Pl',\out',\B')$ is an
incidence-order geometry.

\ind It follows that we may apply all the theorems and definitions of
incidence-order geometry to $(\P',\L',\Pl',\out',\B')$.

\ind Also, by theorem~7.21, the inclusion function
$i:(\P',\L',\Pl',\out',\B') \to \iogeom{}$ is a monomorphism of incidence-order
geometries. We use this in claim~8 below.

\medbreak

\ind \claim7{$\forall l,m:\L'\ ((l \parallel m)^S \iff l \parallel m)$}

\ind Consider any lines $l,m:\L'$.

\iind Suppose $(l \parallel m)^S$.

\iiind By theorem~8.4(i) construct a point $a \in l$ such that $\set l \constr
a$.

\iiind Construct the projection $a^* \equiv \pi_m(a)$.

\iiind By theorem~8.10(ii) $\set{m,a} \constr a^*$.

\iiind Then $\set{l,m} \constr a,a^*$,

\iiind so $S \constr a,a^*$, so $a,a^*: \P'$,

\iiind so, since $(l \parallel m)^S$, this gives $a \apart a^*$,

\iiind so by theorem~4.70(ii) $a \out m$,

\iiind so $l \apart m$.

\iiind Since $(l \parallel m)^S$ choose a plane $P:\Pl'$ such that
$(l,m \liesin P)^S$, i.e., by claim~3, $l,m \liesin P$.

\iiind Suppose $l \meets m$.

\iiiind Then, by claim~4, $(l \meets m)^S$,

\iiiind so choose a point $b:\P'$ such that $b \in l,m$.

\iiiind Then since $(l \parallel m)^S$ this implies $b \apart b$,

\iiiind which is a contradiction.

\iiind This shows that $\NOT\, l \meets m$.

\iiind Hence by theorem~2.33(iii) $l \parallel m$.
\iind This shows that $(l \parallel m)^S \imp l \parallel m$.

\iind Suppose $l \parallel m$.

\iiind Then $l \apart m$.

\iiind Choose a plane $P$ such that $l,m \liesin P$.

\iiind By theorem~8.6(ii) $\set{l,m} \constr P$,

\iiind so $S \constr P$, so $P:\Pl'$.

\iiind By claim~3, $(l,m \liesin P)^S$.

\iiind Thus $\exists P:\Pl'\ (l,m \liesin P)^S$.

\iiind We also have $\forall a\from l\ \forall b\from m\ a \apart b$,

\iiind so $\forall a:\P'\ (a \from l \imp \forall b:\P'\ (b \from m \imp
a \apart b))$.

\iiind Thus $(l \parallel m)^S$.

\iind This shows that $l \parallel m \imp (l \parallel m)^S$.

\ind This shows that $\forall l,m:\L'\ ((l \parallel m)^S \iff l
\parallel m)$, as claimed.

\medbreak

\ind \claim8{$\forall a,b,c:\P'\ (c \out \seg ab \iff (c \out \seg
ab)^S)$}

\ind This is given by theorem~7.14 (note that $\G$ satisfies the
closest-point hypothesis since it is an incidence-order-congruence geometry; see
theorem~4.1).

\medbreak

\ind \claim9{$(\P', \L', \Pl', \out', \B', \shorter')$ is an
incidence-order-congruence geometry}

\ind We must verify that the axioms~4.1--4.7 hold in $(\P', \L', \Pl', \out',
\B', \shorter')$.

\ind It is immediate that \ax{4.1}, \ax{4.3}, \ax{4.4}, \ax{4.6} and \ax{4.7}
hold, using claim~8 for axiom~4.4 and claim~5 for axiom~4.6.

\smallbreak

\ind Consider any separate points $a,b:\P'$ and separate points
$a',c':\P'$.

\iind Construct the point $b' \equiv C_2(c',a',a,b)$.

\iind Thus $\B(c',a',b')$ and $\C ab$,

\iind and $\set{a,b,a',c'} \constr b'$,

\iind so $S \constr b'$, so $b':\P'$.

\iind Thus $\exists b':\P'\ (\B(c',a',b') \and \C ab)$.

\ind This shows that $\forall^\# a,b:\P'\ \forall^\# a',c':\P'\ \exists
b':\P'\ (\B(c',a',b') \and \C ab)$, i.e., \ax{4.2}.

\smallbreak

\ind Consider any contralinear points $a,b,c:\P'$ and contralinear points
$a',b',d':\P'$ such that $\C ab$.

\iind By theorem~4.15(iii) choose the point $c'$ such that $c'
\simapart_{a'b',a'b'd'} d'$ and $\C ac$ and $\C bc$.

\iind Hence choose a point $e'\from a'b'$ such that $\B(d',e',c')$.

\iind Now $\triangle abc \cong \triangle{a'}{b'}{c'}$, so by
theorem~8.12(ii) $\set{a,b,c,a',a'b',a'b'c'} \constr c'$,

\iind where $a'b'c' = a'b'd'$.

\iind Also $d' \apart c'$ and $d' \out a'b'$, so $d'c' \apart a'b'$, and $e' \in
d'c',a'b'$, so $d'c' \meets_{e'} a'b'$,

\iind so by theorem~8.6(iii) $\set{d'c',a'b'} \constr e'$.

\iind Thus $\set{a,b,c,a',b',d'} \constr a'b',a'b'd',c',d'c',e'$,

\iind so $S \constr c',e'$, so $c',e':\P'$.

\iind Thus $\exists e',c':\P'\ (e' \in a'b' \and \B(d',e',c') \and \C ac
\and \C bc)$.

\ind This shows that $\forall^\text{cl} a,b,c:\P'\ \forall^\text{cl}
a',b',d':\P'\ (\C ab \imp \exists e',c':\P'\ (e' \in a'b' \and \B(d',e',c') \and
\C ac \and \C bc))$, i.e., \ax{4.5}.

\smallbreak

\ind This completes the proof that $(\P', \L', \Pl', \out', \B', \shorter')$ is
an incidence-order-congruence geometry, and hence is a subgeometry of $\G$.

\medbreak

\ind \claim{10}{$(\P', \L', \Pl', \out', \B', \shorter')$ is Euclidean}

\ind We must verify that the axioms~3.1 and 3.2 hold in $(\P', \L', \Pl', \out',
\B', \shorter')$.

\ind Consider any line $l:\L'$ and any point $a:\P'$ such that $a \out l$.

\iind By theorem~3.3(i) choose the line $m$ such that $a \in m$ and $l \parallel
m$.

\iind Then by theorem~8.7(i) $\set{l,a} \constr m$,

\iind so $S \constr m$, so $m:\L'$,

\iind so, by claim~7, $(l \parallel m)^S$,

\iind so $\exists m:\L'\ (a \in m \and (l \parallel m)^S)$.

\ind This shows that $\forall l:\L'\ \forall a:\P'\ (a \out l \imp
\exists m:\L'\ (a \in m \and (l \parallel m)^S))$,
i.e., \ax{3.1}.

\smallbreak

\ind \ax{3.2} follows from axiom~3.2 using the fact that the relations $l
\liesin P$ and $l \meets m$ are absolute (claims~3,4).

\smallbreak

\ind This completes the proof that $(\P', \L', \Pl', \out', \B', \shorter')$ is
Euclidean.

\medbreak

\ind It follows immediately from the rule $\forall u,v\ (u=v \imp \set u
\constr v)$ that $(\P', \L', \Pl', \out', \B', \shorter')$ is full.

This proves the theorem. \qed }

\medskip\f
There is an alternative approach to defining constructibility, based on models
of geometry, as follows, which will turn out to be equivalent to $\constrE$.

\defn A point, line or plane $u:\PLP$ is \i{constructible} from a set of
points, lines and planes $S \subseteq \PLP$, written $S \constrD u$, iff, for
every full Euclidean incidence-order-congruence subgeometry
$\G'\equiv\iocgeom{'}$ of $\G$ such that $S \subseteq \P'\cup\L'\cup\Pl'$ and
$a_0,b_1,b_2,b_3:\P'$, we have $u:\P'\cup\L'\cup\Pl'$.

\theorem 8.17.

\item{(i)} $\forall u,v:\PLP\ (u = v \imp \set u \constrD v)$

\item{(ii)} $\forall S,T \subseteq \PLP\ \forall u,v:\PLP\ (S \constrD u \and
\set u \cup T \constrD v \imp S \cup T \constrD v)$

\item{(iii)} $\forall S,T \subseteq \PLP\ \forall u:\PLP\ (S \subseteq T \and S
\constrD u \imp T \constrD u)$

\item{(iv)} $\emptyset \constrD a_0 \and \emptyset \constrD b_1 \and \emptyset
\constrD b_2 \and \emptyset \constrD b_3$

\item{(v)} $\forall l\ \forall^\#a,b\from l\ \set{a,b} \constrD l$

\item{(vi)} $\forall P\ \forall^\text{cl} a,b,c\from P\ \set{a,b,c} \constrD P$

\item{(vii)} $\forall P\ \forall l\ (P \meets l \imp \set{P,l} \constrD
C_1(P,l))$

\item{(viii)} $\forall^\# a,b\ \forall^\# c,d\ \set{a,b,c,d} \constrD
C_2(a,b,c,d)$

\item{(ix)} $\forall S \subseteq \PLP\ \forall u:\PLP\ (S \constrE u \iff S
\constrD u)$

\indentedlayout{

\proof

(i) holds because the subgeometry $\G'$ is full.

\medbreak

(ii,iii) are immediate.

\medbreak

(iv) holds because the subgeometry $\G'$ contains $a_0,b_1,b_2,b_3$.

\medbreak

(v)

Consider any line $l$ and any separate points $a,b\in l$.

\ind Consider any full Euclidean incidence-order-congruence subgeometry $\G'
\equiv \iocgeom{'}$ of $\G$ such that $\set{a,b} \subseteq \P'\cup\L'\cup\Pl'$
and $a_0,b_1,b_2,b_3:\P'$.

\iind Since $\G'$ satisfies axiom~1.2, choose a line $l':\L'$ such that
$a,b \in l'$.

\iind By theorem~1.2(i) (applied to $\G$), $l=l'$,

\iind so, since $\G'$ is full, $l:\L'$.

\ind This shows that $\set{a,b} \constrD l$.

This shows that $\forall l\ \forall^\#a,b\from l\ \set{a,b} \constrD l$.

\medbreak

(vi)

Consider any plane $P$ and any contralinear points $a,b,c\in P$.

\ind Consider any full Euclidean incidence-order-congruence subgeometry $\G'
\equiv \iocgeom{'}$ of $\G$ such that $\set{a,b,c} \subseteq \P'\cup\L'\cup\Pl'$
and $a_0,b_1,b_2,b_3:\P'$.

\iind Since $\forall l\ a;b;c \out l$ we have $\forall l:\L'\ a;b;c \out
l$, i.e., $a,b,c$ are contralinear in $\G'$,

\iind so since $\G'$ satisfies axiom~1.5 choose a plane $P':\Pl'$ such that
$a,b,c \in P'$.

\iind By theorem~1.7(i) (applied to $\G$), $P=P'$,

\iind so, since $\G'$ is full, $P:\Pl'$.

\ind This shows that $\set{a,b,c} \constrD P$.

This shows that $\forall P\ \forall^\text{cl} a,b,c\from P\ \set{a,b,c} \constrD
P$.

\medbreak

(vii)

Consider any plane $P$ and any line $l$ such that $P \meets l$.

\ind Then $C_1(P,l) \equiv f$, where $P \meets_f l$.

\ind Consider any full Euclidean incidence-order-congruence subgeometry $\G'
\equiv \iocgeom{'}$ of $\G$ such that $\set{P,l} \subseteq \P'\cup\L'\cup\Pl'$
and $a_0,b_1,b_2,b_3:\P'$.

\iind By theorem~7.21 the inclusion function $i:\G'\to\G$ is a monomorphism
of incidence-order-congruence geometries,

\iind so by theorem~7.18(vi) $P \meets l$ in $\G'$,

\iind so choose the point $f':\P'$ such that $P \meets_{f'} l$ in $\G'$.

\iind Then $f,f' \in P,l$,

\iind so $f = f'$,

\iind so, since $\G'$ is full, $f:\P'$.

\ind This shows that $\set{P,l} \constrD f$.

This shows that $\forall P\ \forall l\ (P \meets l \imp \set{P,l} \constrD
C_1(P,l))$.

\medbreak

(viii)

Consider any separate points $a,b$ and any separate points $c,d$.

\ind Then $C_2(a,b,c,d) \equiv e$, where $\B(a,b,e)$ and $\seg cd \cong \seg
be$.

\ind Consider any full Euclidean incidence-order-congruence subgeometry
$\G'\equiv\iocgeom{'}$ of $\G$ such that $\set{a,b,c,d} \subseteq
\P'\cup\L'\cup\Pl'$ and $a_0,b_1,b_2,b_3:\P'$.

\iind Since $\G'$ satisfies axiom~4.2 choose a point $e':\P'$ such that
$\B'(a,b,e')$ and $\seg cd \cong' \seg b{e'}$.

\iind Then $\B(a,b,e')$ and $\seg cd \cong \seg b{e'}$,

\iind so $e \sim_b e'$ and $\seg be \cong \seg cd \cong \seg b{e'}$,

\iind so by theorem~4.3(iv) $e = e'$,

\iind so, since $\G'$ is full, $e:\P'$.

\ind This shows that $\set{a,b,c,d} \constrD e$.

This shows that $\forall^\#a,b\ \forall^\#c,d\ \set{a,b,c,d} \constrD
C_2(a,b,c,d)$.

\medbreak

(ix)

By parts~(i--viii), the relation $\constrD$ satisfies all the defining clauses
of $\constrE$,

but $\constrE$ is the minimum such relation,

so $\forall S\ \forall u\ (S \constrE u \imp S \constrD u)$.

Conversely consider any set $S \subseteq \PLP$ and any $u:\PLP$ such that $S
\constrD u$.

\ind Define $S' \equiv \comp{u:\PLP}{S \constr u}$.

\ind This set is closed under $\constr$,

\ind so by theorem~8.16 define the full Euclidean incidence-order-congruence
subgeometry $\G' \equiv (S' \cap \P, S' \cap \L, S' \cap \Pl,\out', \B',
\shorter')$, where $\out', \B', \shorter'$ are the restrictions of $\out, \B,
\shorter$ to $S' \cap \P, S' \cap \L, S' \cap \Pl$.

\ind Note that $S \subseteq S'$ and $a_0,b_1,b_2,b_3:S' \cap \P$,

\ind so since $S \constrD u$ this implies $u:S'$,

\ind i.e., $S \constr u$.

This shows that $\forall S\subseteq\PLP\ \forall u:\PLP\ (S \constrD u \imp S
\constr u)$. \qed }

\medbreak\f
All three constructibility relations may be extended to allow sets, rather than
single items, on the right-hand side. We can then define equivalence relations
between sets.

\defn
$$\eqalign{
&\forall S,T \subseteq \P \cr
&\forall S,T \subseteq \PLP \cr
&\forall S,T \subseteq \PLP \cr
}
\quad
\eqalign{
S \constrB T &\iff \forall a:T\ S \constrB a, \cr
S \constrE T &\iff \forall u:T\ S \constrE u, \cr
S \constrD T &\iff \forall u:T\ S \constrD u, \cr
}
\quad
\eqalign{
S \equivB T &\iff S \constrB T \and T \constrB S \cr
S \equivE T &\iff S \constrE T \and T \constrE S \cr
S \equivD T &\iff S \constrD T \and T \constrD S. \cr
}$$
Of course, $\constrE$ is equivalent to $\constrD$, and $\equivE$ is equivalent
to $\equivD$.

\theorem 8.18.

\item{(i)} For any indexed sets $(S_i)_{i:I}$, $(T_i)_{i:I}$ of sets of points,
\newline
$\forall i:I\ S_i \constrB T_i \imp \bigcup_{i:I} S_i \constrB \bigcup_{i:I}
T_i$ and $\forall i:I\ S_i \equivB T_i \imp \bigcup_{i:I} S_i \equivB
\bigcup_{i:I} T_i$.

\smallskip

\item{(ii)} For any indexed sets $(S_i)_{i:I}$, $(T_i)_{i:I}$ of sets of points,
lines and planes, \newline $\forall i:I\ S_i \constrE T_i \imp \bigcup_{i:I} S_i
\constrE \bigcup_{i:I} T_i$ and $\forall i:I\ S_i \equivE T_i \imp \bigcup_{i:I}
S_i \equivE \bigcup_{i:I} T_i$.

\smallskip

\item{(iii)} For any indexed sets $(S_i)_{i:I}$, $(T_i)_{i:I}$ of sets of
points, lines and planes, \newline $\forall i:I\ S_i \constrD T_i \imp
\bigcup_{i:I} S_i \constrD \bigcup_{i:I} T_i$ and $\forall i:I\ S_i \equivD T_i
\imp \bigcup_{i:I} S_i \equivD \bigcup_{i:I} T_i$.

\indentedlayout{

\proof The variable $i$ ranges over $I$ in this proof.

(i)

Consider any indexed sets $(S_i)_i$, $(T_i)_i$ of sets of points.

\ind Suppose $\forall i\ S_i \constrB T_i$.

\iind This means $\forall i\ \forall a:T_i\ S_i \constrB a$,

\iind so $\forall i\ \forall a:T_i\ \bigcup_i S_i \constrB a$,

\iind so $\forall a:\bigcup_i T_i\ \bigcup_i S_i \constrB a$,

\iind i.e., $\bigcup_i S_i \constrB \bigcup_i T_i$.

\ind This shows that $\forall i\ S_i \constrB T_i \imp \bigcup_i S_i \constrB
\bigcup_i T_i$.

\ind It follows immediately that $\forall i:I\ S_i \equivB T_i \imp
\bigcup_{i:I} S_i \equivB \bigcup_{i:I} T_i$.

This proves part~(i).

\medbreak

(ii,iii) are proved the same way. \qed }

\theorem 8.19.

\item{(i)} $\forall S,T,U,V \subseteq \PLP\ (S \constrE T \and T \cup U
\constrE V \imp S \cup U \constrE V)$

\item{(ii)} $\forall S,T,U,V \subseteq \PLP\ (S \constrD T \and T \cup U
\constrD V \imp S \cup U \constrD V)$

\indentedlayout{

\proof

(ii) is immediate.

(i) could be proved by a compactness argument, but it is easier to infer it from
(ii), since $\constrE$ and $\constrD$ are equivalent. \qed }

\subhead{8.3. Constructibility for numbers}
Now we consider the Pythagorean ordered field of directed vector ratios
of the geometry $\G$; recall that this field is referred to in this chapter as
$\Cal R \equiv \orf{}$, and its elements are called \i{numbers}.

As usual we have the induced monomorphism $\rat\cdot:\Cal Q \to \Cal R$, where
$\Cal Q$ is the ordered field of rationals, with $\rat 0 = 0$ and $\rat 1
= 1$.

Recall that a subfield $\Cal R' \equiv \orf{'}$ of $\Cal R \equiv \orf{}$ is
\i{full} iff $\forall x,y:\R\ (x:\R' \and x = y \imp y:\R')$.

I shall define a relation $A \constrH x$ between a set of numbers $A$ and a
number $x$, meaning that $x$ is \i{Pythagorean-constructible} from $A$, in two
equivalent ways (which are analogous to $\constrE$ and $\constrD$).

{\def\defn#1.{\medskip\goodbreak\f{\mildbf Def$^{\bold n}$ #1.} }

\defn 1. $\constrH$ is the minimum relation satisfying the clauses
$$\eqalignno{
&\emptyset \constrH 1 &(1) \cr
&\forall x,y\ (x=y \imp \set{x} \constrH y) &(2) \cr
&\forall A,B\ \forall x,y\ (A \constrH x \and \set{x} \cup B \constrH y \imp
A \cup B \constrH y) &(3) \cr
&\forall A,B\ \forall x\ (A \subseteq B \and A \constrH x \imp B \constrH x)
&(4) \cr
&\forall x,y\ \set{x,y} \constrH x+y &(5) \cr
&\forall x\ \set{x} \constrH -x &(6) \cr
&\forall x,y\ \set{x,y} \constrH xy &(7) \cr
&\forall x\ (x \apart 0 \imp \set{x} \constrH x\inv) &(8) \cr
&\forall x,y\ (x \apart 0 \imp \set{x,y} \constrH \sqrt{x^2+y^2}). &(9)
}$$

\defn 2. $A \constrH x$ iff, for every full Pythagorean subfield $\Cal R'
\equiv \orf{'}$ of $\Cal R$ such that $A \subseteq \R'$, we have $x:\R'$.

}

\theorem 8.20. The two definitions of $\constrH$ are equivalent.

\indentedlayout{

\def\constrp{\mapsto_{p1}} \def\constrP{\mapsto_{p2}}

\proof

In this proof we shall call the relation defined by the first definition
$\constrp$ and the relation defined by the second one $\constrP$.

($\constrp \imp \constrP$)

The relation $\constrP$ satisfies the defining clauses of $\constrp$; I shall
give the proof only for the last clause.

Consider any $x,y:\R$ such that $x \apart 0$.

\ind Since $\Cal R$ is Pythagorean, define $z \equiv \sqrt{x^2+y^2}$, i.e., $z$
is the unique positive element of $\R$ such that $z^2 = x^2+y^2$, by
theorem~0.26.

\ind Consider any full Pythagorean subfield $\Cal R' \equiv \orf{'}$ of $\Cal
R$ such that $\set{x,y} \subseteq \R'$.

\iind Since $\Cal R'$ is Pythagorean, by theorem~0.26 choose the positive
$z':\R'$ such that $(z')^2 = x^2+y^2$.

\iind Since $z$ is unique in $\Cal R$ we must have $z=z'$,

\iind so, since $\Cal R'$ is full, $z:\R'$.

\ind This shows that $\set{x,y} \constrP \sqrt{x^2+y^2}$.

This shows that $\forall x,y:\R\ (x \apart 0 \imp \set{x,y} \constrP
\sqrt{x^2+y^2})$, as required.

However, $\constrp$ is the minimum relation satisfying the defining clauses,

so $\forall A\ \forall x\ (A \constrp x \imp A \constrP x)$.

\medbreak

($\constrP \imp \constrp$)

Consider any set $A \subseteq \R$ and any $x:\R$ such that $A \constrP x$.

\ind Define $\R_p(A) \equiv \comp{y:\R}{A \constrp y}$,

\ind and note that $\R_p(A)$ is closed under $+,-,\times$ and inverse.

\ind So we may define a subfield $\Cal R_p(A) \equiv
(\R_p(A),=',\apart',<',\le',0,1,+',-',\times')$ of $\Cal R$, where
$=',\apart',<',\le',+',-',\times'$ are the restrictions of the usual
$=,\apart,<,\allowbreak\le,\allowbreak+,-,\times$ to $\R_p(A)$.

\ind $\Cal R_p(A)$ is also full and Pythagorean, with $A \subseteq \R_p(A)$.

\ind Thus since $A \constrP x$ this implies $x:\R_p(A)$,

\ind i.e., $A \constrp x$.

This shows that $\forall A\ \forall x\ (A \constrP x \imp A \constrp x)$.

\medbreak

Hence the two definitions of $\constrH$ are equivalent. \qed }

\theorem 8.21. $\forall q:\Q\ \, \emptyset \constrH \rat q$.

\indentedlayout{

\proof

By induction $\forall n:\Z^+\ \set 1 \constrH \rat n$.

Also $\forall n:\Z^+ \set{\rat n} \constrH \rat{-n}$.

Also $\set{1,\rat{-1}} \constrH 0$.

Thus $\forall n:\Z\ \, \emptyset \constrH \rat n$.

Also $\forall m:\Z\ \forall n:\Z^{\ne0}\ \set{\rat m,\rat n} \constrH \rat
n\inv, \medrat{\frac mn}$.

Thus $\forall q:\Q\ \, \emptyset \constrH \rat q$. \qed }

\medbreak\f
The numeric constructibility relation may be extended to allow sets of numbers
on the right-hand side, with an equivalence relation between sets of numbers.

\defn
$$ \forall A,B \subseteq \R
\qquad
A \constrH B \iff \forall x:B\ A \constrH x,
\qquad
A \equivH B \iff A \constrH B \and A \constrH B. $$

\theorem 8.22. For any $A,B,C,D \subseteq \R$, if $A \constrH B$ and $B \cup C
\constrH D$ then $A \cup C \constrH D$.

\indentedlayout{

\proof This follows immediately from definition~2 of $\constrH$. \qed }

\subhead{8.4. Relation between geometric and numeric constructibility}
Recall from \S8.2 that we chose an orthonormal coordinate
frame $(a_0,b_1,b_2,b_3)$. This defines a coordinate function $f:\P\to\R^3$ (see
\S3.8). By theorem~7.24 this can be extended to an isomorphism
$f:\G\to\IOCG(\Cal R)$ of incidence-order-congruence geometries.

\defn The \i{numeric content} of a set of points $S \subseteq \P$, written
$NC(S)$, is defined by
$$ NC(S) \equiv \comp{x,y,z}{\exists a:S\ f(a) = (x,y,z)} $$

\defn The \i{point representation} of a set of numbers $A \subseteq \R$, written
$PR(A)$, is defined by
$$ PR(A) \equiv \comp{f\inv(x,0,0)}{x:A}. $$

\theorem 8.23.

\item{(i)} For any indexed set $(S_i)_{i:I}$ of points, $NC\bigl( \bigcup_{i:I}
S_i \bigr) = \bigcup_{i:I} NC(S_i)$.

\item{(ii)} $\forall S,T \subseteq \P\ (S \subseteq T \imp NC(S) \subseteq
NC(T))$

\item{(iii)} For any indexed set $(A_i)_{i:I}$ of numbers, $PR\bigl(
\bigcup_{i:I} A_i \bigr) = \bigcup_{i:I} PR(A_i)$.

\item{(iv)} $\forall A,B \subseteq \R\ (A \subseteq B \imp PR(A) \subseteq
PR(B))$

\indentedlayout{

\proof These are immediate. \qed }

\bigbreak\f
The next theorem shows that $NC$ and $PR$ are inverses of each other, up to
equivalence.

\theorem 8.24.

\item{(i)} $\forall S\subseteq\P\ PR(NC(S)) \equivE S$

\item{(ii)} $\forall A\subseteq\R\ NC(PR(A)) \equivH A$

\indentedlayout{

\proof

(i)

Consider any point $c$.

\ind Recall that $f(c) \equiv (f_1(c_1), f_2(c_2), f_3(c_3))$,

\ind where $\pi_1,\pi_2,\pi_3$ are the projection functions onto the coordinate
axes $a_0b_1$, $a_0b_2$, $a_0b_3$, and $c_1 \equiv \pi_1(c)$, $c_2 \equiv
\pi_2(c)$, $c_3 \equiv \pi_3(c)$, and $f_1,f_2,f_3$ are the coordinate functions
for the axes.

\ind Now $\emptyset \constr a_0, b_1, b_2, b_3, a_0b_1, a_0b_2, a_0b_3$,

\ind and by theorem~8.10(ii) $\set{a_0b_1, c} \constr c_1$ and $\set{a_0b_2, c}
\constr c_2$ and $\set{a_0b_3, c} \constr c_3$.

\ind By theorem~4.83(v) choose the points $d,e$ such that
$T_{a_0b_2}^{a_0b_1}(c_2, d)$ and $T_{a_0b_3}^{a_0b_1}(c_3, e)$.

\ind By theorem~8.11 $\set{a_0,b_1,b_2,c_2} \constr d$
and $\set{a_0,b_1,b_3,c_3} \constr e$,

\ind and since $T_{a_0b_1}^{a_0b_2}(d, c_2)$ and $T_{a_0b_1}^{a_0b_3}(e, c_3)$
we also have $\set{a_0,b_1,b_2,d} \constr c_2$ and $\set{a_0,b_1,b_3,e} \constr
c_3$.

\ind By theorem~5.33(i) $f_2(c_2) = f_1(d)$ and $f_3(c_3) =
f_1(e)$,

\ind so $(f_1(c_1),0,0) = f(c_1)$ and $(f_2(c_2),0,0) = f(d)$ and
$(f_3(c_3),0,0) = f(e)$.

\ind Thus $PR(NC(\set c)) = PR(\set{f_1(c_1), f_2(c_2),
f_3(c_3)}) = \set{c_1, d, e}$.

\ind By construction $\set c \constr c_1, c_2, c_3, d, e$,

\ind so $\set c \constr PR(NC(\set c))$.

\ind By theorem~3.64(i) $\vec{a_0}c = \vec{a_0}{c_1} + \vec{a_0}{c_2} +
\vec{a_0}{c_3}$,

\ind so by theorem~8.13(iv) $\set{a_0,c_1,c_2,c_3} \constr c$.

\ind Hence by construction $PR(NC(\set c)) = \set{c_1,d,e} \constr c_2, c_3, c$.

\ind Thus $PR(NC(\set c)) \constr \set c$.

This shows that $\forall c\ PR(NC(\set c)) \equivE \set c$.

Hence, for any set $S \subseteq \P$, by theorem~8.23 and theorem~8.18(ii)
$PR(NC(S)) = \bigcup_{c:S} PR(NC(\set c)) \equivE \bigcup_{c:S} \set c = S$.

\medbreak

(ii)

For any $x:\R$, $NC(PR(\set x)) \equiv NC(\set{f\inv(x,0,0)}) = \set{x,0}$.

Consider any set $A \subseteq \R$.

\ind By theorem~8.23 $NC(PR(A)) = \bigcup_{x:A} NC(PR(\set x)) =
\bigcup_{x:A} \set{x,0}$.

\ind so $A \subseteq NC(PR(A)) \subseteq A \cup \set 0$. (We can always say
this much, even though we don't know whether $A$ is inhabited.)

\ind But $\emptyset \constrH 0$, so $A \constrH A \cup \set 0$.

\ind Thus $NC(PR(A)) \constrH A$ and $A \constrH NC(PR(A))$,

\ind so $NC(PR(A)) \equivH A$.

This shows that $\forall A\subseteq\R\ NC(PR(A)) \equivH A$. \qed }

\bigbreak\f
The next theorem is our goal: it relates constructibility of points to
constructibility of numbers.

\theorem 8.25.

\item{(i)} $\forall S,T \subseteq \P\ (S \constrE T \iff NC(S) \constrH NC(T))$

\item{(ii)} $\forall A,B \subseteq \R \ (A \constrH B \iff PR(A) \constrE
PR(B))$

\indentedlayout{

\proof

(i, left-to-right)

Define a relation $\constrstar$ between sets of points and points by
$$ \forall S \subseteq \P\ \forall a:\P\ (S \constrstar a \iff NC(S) \constrH
NC(\set a)). $$

I shall begin by showing that $\constrstar$ satisfies the defining clauses
(1--5) of $\constrB$.

\smallbreak

Consider any points $a,b$ such that $a=b$.

\ind Now $NC(\set a) = \set{a_1,a_2,a_3}$ and $NC(\set b) =
\set{b_1,b_2,b_3}$, where $f(a) = (a_1,a_2,a_3)$ and $f(b) = (b_1,b_2,b_3)$,
for $a_1,a_2,a_3,b_1,b_2,b_3:\R$. (Note that $b_1,b_2,b_3$ are not points of the
coordinate frame in this proof.)

\ind But $f(a) = f(b)$, so $a_1 = b_1$ and $a_2 = b_2$ and $a_3 = b_3$,

\ind so $\set{a_1,a_2,a_3} \constrH b_1,b_2,b_3$, using the rule $\forall x,y\
(x = y \imp \set x \constrH y)$,

\ind so $NC(\set a) \constrH \set{b_1,b_2,b_3} = NC(\set b)$,

\ind i.e., $\set a \constrstar b$.

This shows that $\forall a,b\ (a=b \imp \set a \constrstar b)$.~(1)

\smallbreak

Consider any sets $S,T \subseteq \P$ and any points $a,b$ such that $S
\constrstar a$ and $\set a \cup T \constrstar b$.

\ind This means $NC(S) \constrH NC(\set a)$ and $NC(\set a) \cup NC(T) = NC(\set
a \cup T) \constrH NC(\set b)$,

\ind so by theorem~8.22 $NC(S \cup T) = NC(S) \cup NC(T) \constrH NC(\set b)$,

\ind i.e., $S \cup T \constrstar b$.

This shows that $\forall S,T\ \forall a,b\ (S \constrstar a \and \set a \cup T
\constrstar b \imp S \cup T \constrstar b)$.~(2)

\smallbreak

Consider any sets $S,T \subseteq \P$ and any point $a$ such that $S \subseteq T$
and $S \constrstar a$.

\ind Then $NC(S) \subseteq NC(T)$ (by theorem~8.23(ii)) and $NC(S) \constrH
NC(\set a)$,

\ind so $NC(T) \constrH NC(\set a)$,

\ind i.e., $T \constrstar a$.

This shows that $\forall S,T\ \forall a\ (S \subseteq T \and S \constrstar a
\imp T \constrstar a)$.~(3)

\smallbreak

Consider any contralinear points $a,b,c$ and any separate points $d,e$ such that
$abc \meets de$.

\ind Choose the point $g$ such that $abc \meets_g de$, i.e., $g \equiv
C_1(abc,de)$.

\ind Now $NC(\set{a,b,c,d,e}) =
\set{a_1,a_2,a_3,b_1,b_2,b_3,c_1,c_2,c_3,d_1,d_2,d_3,e_1,e_2,e_3}$, where
$f(a) = (a_1,a_2,a_3)$ and $f(b) = (b_1,b_2,b_3)$ and $f(c) = (c_1,c_2,c_3)$ and
$f(d) = (d_1,d_2,d_3)$ and $f(e) = (e_1,e_2,e_3)$, for $a_1,\ldots e_3:\R$,

\ind and $NC(\set g) = \set{g_1,g_2,g_3}$, where $f(g) = (g_1,g_2,g_3)$,
for $g_1,g_2,g_3:\R$.

\ind Since $g \in de$, by theorem~3.67(ii) choose $t:\R$ such that $f(g) = f(d)
+ t(f(e)-f(d))$.

\ind Define a triple $z \equiv (f(b)-f(a)) \times (f(c)-f(a))$.

\ind Since $a,b,c$ are contralinear theorem~3.68(i) gives $f(b)-f(a) \propapart
f(c)-f(a)$,

\ind so by theorem~0.55(ii) $z \apart \0$.

\ind Now $(f(b)-f(a))\cdot z = 0$ and $(f(c)-f(a))\cdot z = 0$,

\ind so since $g \in abc$ theorem~3.69(iii) gives $f(g) \cdot z = f(a) \cdot z$,

\ind so $f(d) \cdot z + t(f(e)-f(d)) \cdot z = f(a) \cdot z$.

\ind Since $abc \meets de$, we have $d;e \out abc$.

\ind Suppose $d \out abc$.

\iind Then by theorem~3.69(iii) $f(d) \cdot z \apart f(a) \cdot z = f(g) \cdot
z$,

\iind so $(f(g)-f(d)) \cdot z \apart 0$,

\iind but since $g \in de$ theorem~3.67(iii) gives $f(g)-f(d) \propto
f(e)-f(d)$,

\iind so, since $f(e)-f(d) \apart \0$, theorem~0.49(iv) gives $(f(e)-f(d))
\cdot z \apart 0$.

\ind This shows that $d \out abc \imp (f(e)-f(d)) \cdot z \apart 0$.

\ind Similarly $e \out abc \imp (f(e)-f(d)) \cdot z \apart 0$.

\ind Thus in both cases $(f(e)-f(d)) \cdot z \apart 0$.

\ind Then we can solve for $t$, giving $t = \frac{(f(a)-f(d)) \cdot
z}{(f(e)-f(d)) \cdot z}$.

\ind Now $\set{a_1,a_2,a_3,b_1,b_2,b_3,c_1,c_2,c_3,d_1,d_2,d_3,e_1,e_2,e_3}
\constrH t$,

\ind so since $\forall i:\set{1,2,3}\ g_i = d_i + t(e_i-d_i)$ this gives

\ind $\set{a_1,a_2,a_3,b_1,b_2,b_3,c_1,c_2,c_3,d_1,d_2,d_3,e_1,e_2,e_3}
\constrH g_1,g_2,g_3$.

\ind Thus $NC(\set{a,b,c,d,e}) \constrH \set{g_1,g_2,g_3} = NC(\set g)$,

\ind i.e., $\set{a,b,c,d,e} \constrstar g = C_1(abc,de)$.

This shows that $\forall^\text{cl} a,b,c\ \forall^\# d,e\ (abc \meets de \imp
\set{a,b,c,d,e} \constrstar C_1(abc,de))$.~(4)

\smallbreak

Consider any separate points $a,b$ and any separate points $c,d$.

\ind Now $NC(\set{a,b,c,d}) =
\set{a_1,a_2,a_3,b_1,b_2,b_3,c_1,c_2,c_3,d_1,d_2,d_3}$, where $f(a) =
(a_1,a_2,a_3)$ and $f(b) = (b_1,b_2,b_3)$ and $f(c) = (c_1,c_2,c_3)$ and $f(d) =
(d_1,d_2,d_3)$, for $a_1,\ldots d_3:\R$.

\ind Since $a \apart b$ and $c \apart d$ we have $f(a) \apart f(b)$ and $f(c)
\apart f(d)$,

\ind so by theorem~0.51(ii$'$) define $t \equiv \norm{f(d)-f(c)} /
\norm{f(b)-f(a)} > 0$, using the norm function for tuples defined in \S0.21,

\ind and choose a point $e \equiv f\inv(f(b) + t(f(b)-f(a)))$.

\ind Then $f(b)-f(e) = t(f(a)-f(b))$,

\ind so $f(a)-f(b) \isosense f(b)-f(e)$, using the $\isosense$ relation for
tuples defined in \S0.21,

\ind so $\B_0(f(a),f(b),f(e))$, where $\B_0$ is the betweenness relation for
triple models defined in \S0.22,

\ind so by theorem~3.68(ii) $\B(a,b,e)$.

\ind Also $\norm{f(e)-f(b)} = t\norm{f(b)-f(a)} = \norm{f(d)-f(c)}$,

\ind so by theorem~5.58(ii) $\bigl( M^{\seg be}_U \bigr)^2 = \bigl( M^{\seg
cd}_U \bigr)^2$, using the Euclidean length-measurement function $M$ defined in \S5.8,
with the appropriate unit of measurement $U$ for the coordinate frame,

\ind so $M^{\seg be}_U = M^{\seg cd}_U$,

\ind so by theorem~5.43(iii) $\seg be \cong \seg cd$.

\ind Thus $e = C_2(a,b,c,d)$.

\ind Now $NC(\set e) = \set{e_1,e_2,e_3}$, where $f(e) = (e_1,e_2,e_3)$, for
$e_1,e_2,e_3:\R$,

\ind and by construction $\set{a_1,a_2,a_3,b_1,b_2,b_3,c_1,c_2,c_3,d_1,d_2,d_3}
\constrH t$,

\ind and $\forall i:\set{1,2,3}\ e_i = b_i + t(b_i-a_i)$,

\ind so $\set{a_1,a_2,a_3,b_1,b_2,b_3,c_1,c_2,c_3,d_1,d_2,d_3} \constrH
e_1,e_2,e_3$,

\ind so $NC(\set{a,b,c,d}) \constrH \set{e_1,e_2,e_3} = NC(\set e)$,

\ind i.e., $\set{a,b,c,d} \constrstar e = C_2(a,b,c,d)$.

This shows that $\forall^\#a,b\ \forall^\#c,d\ \set{a,b,c,d} \constrstar
C_2(a,b,c,d)$.~(5)

\smallbreak

Thus $\constrstar$ satisfies the defining clauses (1--5) of $\constrB$.

But $\constrB$ is the minimum relation satisfying these clauses.

So $\forall S\subseteq\P\ \forall a\ (S \constrB a \imp S \constrstar a \iff
NC(S) \constrH NC(\set a))$.

Now consider any set of points $S$ and any point $a$ such that $S \constr a$.

\ind By theorem~8.2(i) $\forall T \content S\ T \constrB a$,

\ind so in particular $\set{a_0,b_1,b_2,b_3} \cup S \constrB a$,

\ind and, as just shown, this implies $NC(\set{a_0,b_1,b_2,b_3} \cup S)
\constrH NC(\set a)$.

\ind But $NC(\set{a_0,b_1,b_2,b_3} \cup S) = \set{0,1} \cup NC(S)$ and
$\emptyset \constrH 0,1$,

\ind so $NC(S) \constrH NC(\set a)$.

This shows that $\forall S\subseteq\P\ \forall a\ (S \constr a \imp NC(S)
\constrH NC(\set a))$.

Hence $\forall S,T\subseteq\P\ (S \constr T \iff \forall a:T\ S \constr a \imp
\forall a:T\ NC(S) \constrH NC(\set a) \iff NC(S) \constrH NC(T))$, as required.

\medbreak

(ii, left-to-right)

\def\constrdag{\mathrel{\mapstochar\kern-1.5pt\mapsto^\dagger}}

Define a relation $\constrdag$ between sets of numbers and numbers by
$$ \forall A \subseteq \R\ \forall x:\R\ (A \constrdag x \iff PR(A) \constr
PR(\set{x})). $$

I shall show that $\constrdag$ satisfies the defining clauses (1--9) of
$\constrH$.

(Note that $\set{a_0,b_1,b_2,b_3}$ is the coordinate frame, as usual.)

\smallbreak

First, $PR(\emptyset) = \emptyset \constr b_1 = \set{f\inv(1,0,0)} =
PR(\set{1})$,

i.e., $\emptyset \constrdag 1$.~(1)

\smallbreak

Consider any $x,y:\R$ such that $x = y$.

\ind Then $f\inv(x,0,0) = f\inv(y,0,0)$,

\ind so $PR(\set{x}) = \set{f\inv(x,0,0)} \constr \set{f\inv(y,0,0)} =
PR(\set{y})$,

\ind i.e., $\set{x} \constrdag y$.

This shows that $\forall x,y:\R\ (x=y \imp \set{x} \constrdag y)$.~(2)

\smallbreak

Consider any sets $A,B \subseteq \R$ and any $x:\R$ such that $A \constrdag x$
and $\set{x} \cup B \constrdag y$.

\ind Thus $PR(A) \constr PR(\set{x})$ and $PR(\set{x}) \cup PR(B) = PR(\set{x}
\cup B) \constr PR(\set{y})$,

\ind so by theorem~8.19(i) $PR(A \cup B) = PR(A) \cup PR(B) \constr
PR(\set{y})$,

\ind i.e., $A \cup B \constrdag y$.

This shows that $\forall A,B\ \forall x,y\ (A \constrdag x \and \set{x} \cup B
\constrdag y \imp A \cup B \constrdag y)$.~(3)

\smallbreak

Consider any sets $A,B \subseteq \R$ and any $x:\R$ such that $A \subseteq B$
and $A \constrdag x$.

\ind Then $PR(A) \subseteq PR(B)$ (by theorem~8.23(iv)) and $PR(A) \constr
\set{x}$,

\ind so $PR(B) \constr \set{x}$,

\ind i.e., $B \constrdag x$.

This shows that $\forall A,B\ \forall x\ (A \subseteq B \and A \constrdag x \imp
B \constrdag x)$.~(4)

\smallbreak

Consider any $x,y:\R$.

\ind Now $PR(\set{x,y}) = \set{c,d}$ and $PR(\set{x+y}) = \set{e}$, where $c
\equiv f\inv(x,0,0)$ and $d \equiv f\inv(y,0,0)$ and $e \equiv f\inv(x+y,0,0)$,

\ind so $c,d,e \in a_0b_1$ and $f_1(c) + f_1(d) = x+y = f_1(e)$,

\ind so by theorem~3.54(ii) $\vec{a_0}c + \vec{a_0}d = \vec{a_0}e$.

\ind By theorem~8.13(iv) $\set{a_0,c,d} \constr e$.

\ind Thus $\set{c,d} \constr e$,

\ind so $PR(\set{x,y}) \constr \set e = PR(\set{x+y})$,

\ind i.e., $\set{x,y} \constrdag x+y$.

This shows that $\forall x,y\ \set{x,y} \constrdag x+y$.~(5)

\smallbreak

Consider any $x:\R$.

\ind Now $PR(\set{x}) = \set c$ and $PR(\set{-x}) = \set{d}$, where $c \equiv
f\inv(x,0,0)$ and $d \equiv f\inv(-x,0,0)$,

\ind so $c,d \in a_0b_1$ and $f_1(a_0) - f_1(c) = -x = f_1(d) - f_1(a_0)$,

\ind so by theorem~3.54(i) $\vec c{a_0} = \vec{a_0}d$,

\ind so by theorem~8.13(iii) $\set{c,a_0} \constr d$,

\ind so $\set c \constr d$,

\ind so $PR(\set{x}) \constr \set d = PR(\set{-x})$,

\ind i.e., $\set{x} \constrdag -x$.

This shows that $\forall x\ \set{x} \constrdag -x$.~(6)

\smallbreak

For (7) we first treat the case where $x,y \apart 0$.

Consider any $x,y:\R$ such that $x,y \apart 0$.

\ind Now $PR(\set{x,y}) = \set{c,d}$, where $c \equiv f\inv(x,0,0)$ and $d
\equiv f\inv(y,0,0)$,

\ind so $c,d \in a_0b_1$ and $a_0 \apart c,d$.

\ind Thus $a_0b_1 = a_0d$, so $\vec{a_0}{b_1} \propto \vec{a_0}d$, and
$\vec{a_0}c \apart \0$,

\ind so by theorem~3.35(i) choose the vector $\z$ such that
$\propB{\vec{a_0}{b_1}}{\vec{a_0}d}{\vec{a_0}c}{\z}$.

\ind By theorem~3.25(i) choose the point $e$ such that $\z = \vec{a_0}e$.

\ind By theorem~8.14(ii) $\set{a_0,b_1,d,c} \constr e$,

\ind By theorem~3.35(ii) $\vec{a_0}c \propto \z$ and $\z \apart \0$,

\ind so $e \in a_0c = a_0b_1$ and $a_0 \apart e$.

\ind By theorem~3.35(vii)
$\propB{\vec{a_0}d}{\vec{a_0}{b_1}}{\vec{a_0}e}{\vec{a_0}c}$,

\ind so by theorem~3.55 $(f_1(d)-f_1(a_0))(f_1(b_1)-f_1(a_0))\inv =
(f_1(e)-f_1(a_0))(f_1(c)-f_1(a_0))\inv$,

\ind so $f_1(e) = f_1(c)f_1(d) = xy$,

\ind so $e = f\inv(xy,0,0)$.

\ind By construction $\set{c,d} \constr a_0,b_1,e$,

\ind so $PR(\set{x,y}) = \set{c,d} \constr \set{e} = PR(\set{xy})$,

\ind i.e., $\set{x,y} \constrdag xy$.

This shows that $\forall x,y\!\apart\!0\ \set{x,y} \constrdag xy$.

Now we treat the general case.

Consider any $x,y:\R$.

\ind Then $0 \apart x \OR x \apart 1$ and $0 \apart y \OR y \apart 1$.

\ind As just shown, $0 \apart x,y \imp \set{x,y} \constrdag xy$.

\ind Suppose $0 \apart x$ and $y \apart 1$.

\iind Then $xy = x(y-1) + x$, where $x,y-1 \apart 0$,

\iind so, as just shown, $\set{x,y-1} \constrdag x(y-1)$,

\iind so, using (1--6), $\set{x,y} \constrdag y-1,\, x(y-1),\, x(y-1)+x,\, xy$.

\ind This shows that $0 \apart x \and y \apart 1 \imp \set{x,y} \constrdag xy$.

\ind Similarly $x \apart 1 \and 0 \apart y \imp \set{x,y} \constrdag xy$.

\ind Suppose $x,y \apart 1$.

\iind Then $xy = (x-1)(y-1) + x + y - 1$, where $x-1,y-1 \apart 0$,

\iind so, as just shown, $\set{x-1,y-1} \constrdag (x-1)(y-1)$,

\iind so, using (1--6), $\set{x,y} \constrdag x-1,\, y-1,\, (x-1)(y-1),\,
(x-1)(y-1)+x+y-1,\, xy$.

\ind This shows that $x,y \apart 1 \imp \set{x,y} \constrdag xy$.

\ind Thus in all four cases $\set{x,y} \constrdag xy$.

This shows that $\forall x,y\ \set{x,y} \constrdag xy$.~(7)

\smallbreak

Consider any $x:\R$ such that $x \apart 0$.

\ind Now $PR(\set{x}) = \set c$, where $c \equiv f\inv(x,0,0)$,

\ind so $c \in a_0b_1$ and $a_0 \apart c$,

\ind so $a_0c = a_0b_1$, so $\vec{a_0}c \propto \vec{a_0}{b_1}$,

\ind so by theorem~3.35(i) choose the vector $\z$ such that
$\propB{\vec{a_0}c}{\vec{a_0}{b_1}}{\vec{a_0}{b_1}}\z$.

\ind By theorem~3.25(i) choose the point $d$ such that $\z = \vec{a_0}d$.

\ind By theorem~8.14(ii) $\set{a_0,c,b_1} \constr d$.

\ind By theorem~3.35(ii) $\vec{a_0}{b_1} \propto \z$ and $\z \apart \0$,

\ind so $d \in a_0b_1$ and $a_0 \apart d$.

\ind By theorem~3.55 $(f_1(c)-f_1(a_0))(f_1(b_1)-f_1(a_0))\inv =
(f_1(b_1)-f_1(a_0))(f_1(d)-f_1(a_0))\inv$,

\ind so $f_1(d) = f_1(c)\inv = x\inv$,

\ind so $d = f\inv(x\inv,0,0)$.

\ind By construction $\set c \constr a_0,b_1,d$,

\ind so $PR(\set{x}) = \set c \constr \set{d} = PR(\set{x\inv})$,

\ind i.e., $\set{x} \constrdag x\inv$.

This shows that $\forall x\ (x \apart 0 \imp \set{x} \constrdag x\inv)$.~(8)

\smallbreak

Consider any $x,y:\R$ such that $x \apart 0$.

\ind Since $\R$ is Pythagorean, $\sqrt{x^2+y^2}$ exists.

\ind Now $PR(\set{x,y}) = \set{c,d}$, where $c \equiv f\inv(x,0,0)$ and $d
\equiv f\inv(y,0,0)$,

\ind so $c,d \in a_0b_1$ and $a_0 \apart c$.

\ind By theorem~4.83(v) choose the point $d'$ such that
$T_{a_0b_1}^{a_0b_2}(d,d')$.

\ind Then $d' \in a_0b_2$ and by theorem~5.33(i) $f_2(d') = f_1(d) = y$.

\ind By theorem~8.11 $\set{a_0,b_1,b_2,d} \constr d'$.

\ind By theorem~3.25(i) choose the point $e$ such that $\vec{a_0}c +
\vec{a_0}{d'} = \vec{a_0}e$.

\ind By theorem~3.64(ii) $a_0 \apart e$, so $\vec{a_0}e \apart \0$.

\ind By theorem~3.64(i) $\pi_{a_0b_1}(e) = c$ and $\pi_{a_0b_2}(e) = d'$ and
$\pi_{a_0b_3}(e) = a_0$.

\ind By theorem~8.13(iv) $\set{a_0,c,d'} \constr e$.

\ind By theorem~4.3(iv) choose the point $e'$ such that $e' \sim_{a_0} b_1$ and
$\seg{a_0}{e'} \cong \seg{a_0}e$.

\ind Then $e' \in a_0b_1$ and $a_0 \apart e'$ and $a_0e' = a_0b_1$, so by
theorem~8.12(i) $\set{a_0,e,a_0b_1} \constr e'$.

\ind Now define the Euclidean length-measurement function $M$ (\S5.8) and the inner
product for vectors (\S5.9), taking $U \equiv \seg{a_0}{b_1}$ as unit of
measurement.

\ind Then
$$\eqqalign\quad{
f_1(e')^2 &= \vec{a_0}{e'} \cdot \vec{a_0}{e'} &\text{by theorem~5.57(ii)} \cr
&= \bigl( M^{\seg{a_0}{e'}}_U \bigr)^2
&\text{by theorem~5.52(i)} \cr
&= \bigl( M^{\seg{a_0}e}_U \bigr)^2
&\text{by theorem~5.43(iii)} \cr
&= \norm{f(e)-f(a)}^2 = f_1(c)^2 + f_2(d')^2 + f_3(a_0)^2 &\text{by
theorem~5.58(ii)} \cr
&= x^2 + y^2, &\cr
}$$

\ind so $e' = f\inv(\sqrt{x^2 + y^2},0,0)$.

\ind By construction $\set{c,d} \constr a_0,b_1,b_2,a_0b_1,d',e,e'$,

\ind so $PR(\set{x,y}) = \set{c,d} \constr \set{e'} = PR(\set{\sqrt{x^2 +
y^2}})$,

\ind i.e., $\set{x,y} \constrdag \sqrt{x^2 + y^2}$.

This shows that $\forall x,y\ (x \apart 0 \imp \set{x,y} \constrdag
\sqrt{x^2+y^2})$.~(9)

\smallbreak

Thus $\constrdag$ satisfies the defining clauses (1--9) of $\constrH$.

But $\constrH$ is the minimum relation satisfying these clauses.

So $\forall A\subseteq\R\ \forall x\ (A \constrH x \imp A \constrdag x \iff
PR(A) \constr PR(\set x))$.

Hence $\forall A,B\subseteq\R\ (A \constrH B \iff \forall x:B\ A \constrH x \imp
\forall x:B\ PR(A) \constr PR(\set x) \iff PR(A) \constr PR(B))$, as required.

\medbreak

(i, right-to-left)

Consider any sets of points $S,T$ such that $NC(S) \constrH NC(T)$.

\ind By theorem~8.24(i) and part~(ii, left-to-right),
$S \equivE PR(NC(S)) \constr PR(NC(T)) \equivE T$.

This shows that $\forall S,T\subseteq\P\ (NC(S) \constrH NC(T) \imp S \constr
T)$.

\medbreak

(ii, right-to-left)

Consider any sets $A,B \subseteq\R$ such that $PR(A) \constr PR(B)$.

\ind By theorem~8.24(ii) and part~(i, left-to-right), $A \equivH NC(PR(A))
\constrH NC(PR(B)) \equivH B$.

This shows that $\forall A,B\subseteq\R\ (PR(A) \constr PR(B) \imp A \constrH
B)$. \qed }

\subhead{8.5. Extension of numeric constructibility to square roots}
We now wish to extend the theory by introducing a third geometric construction
operation, $C_3$ (construction using compasses). This will entail extending the
numeric construction operation accordingly. I shall do the latter first.

Assume that $\Cal R$ has positive square roots. Extend the Pythagorean
constructibility relation for numbers, $\constrH$, to all positive square roots
(rather than just square roots of sums of squares), as follows. A number $x:\R$
is \i{constructible using square roots} from a set of numbers $A \subseteq \R$
iff the following relation $A \constrJ x$ holds. Again, I give two equivalent
definitions.

{\def\defn#1.{\medskip\goodbreak\f{\mildbf Def$^{\bold n}$ #1.} }

\defn 1. $\constrJ$ is the minimum relation satisfying the clauses
$$\eqalignno{
&\emptyset \constrJ 1 &(1) \cr
&\forall x,y\ (x=y \imp \set{x} \constrJ y) &(2) \cr
&\forall A,B\ \forall x,y\ (A \constrJ x \and \set{x} \cup B \constrJ y \imp
A \cup B \constrJ y) &(3) \cr
&\forall A,B\ \forall x\ (A \subseteq B \and A \constrJ x \imp B \constrJ x)
&(4) \cr
&\forall x,y\ \set{x,y} \constrJ x+y &(5) \cr
&\forall x\ \set{x} \constrJ -x &(6) \cr
&\forall x,y\ \set{x,y} \constrJ xy &(7) \cr
&\forall x\ (x \apart 0 \imp \set{x} \constrJ x\inv) &(8) \cr
&\forall x\ (x > 0 \imp \set x \constrJ \sqrt x). &(9)
}$$

\defn 2. $A \constrJ x$ iff, for every full subfield $\Cal R' \equiv \orf{'}$
of $\Cal R$ with positive square roots, such that $A \subseteq \R'$, we have
$x:\R'$.

}

\theorem 8.26. The two definitions of $\constrJ$ are equivalent.

\indentedlayout{

\def\constrs{\mapsto_{s1}} \def\constrS{\mapsto_{s2}}

\proof

In this proof we shall call the relation defined by the first definition
$\constrs$ and the relation defined by the second one $\constrS$.

($\constrs \imp \constrS$)

The relation $\constrS$ satisfies the defining clauses of $\constrs$; I shall
give the proof only for the last clause.

Consider any $x > 0$.

\ind Since $\Cal R$ has positive square roots, define $z \equiv \sqrt x$, i.e.,
$z$ is the positive element of $\R$ such that $z^2 = x$, which is unique by
theorem~0.23(xxv).

\ind Consider any full subfield $\Cal R' \equiv \orf{'}$ of $\Cal
R$ with positive square roots, such that $\set{x} \subseteq \R'$.

\iind Since $\Cal R'$ has positive square roots, choose positive
$z':\R'$ such that $(z')^2 = x$.

\iind Since $z$ is unique in $\Cal R$ we must have $z=z'$,

\iind so, since $\Cal R'$ is full, $z:\R'$.

\ind This shows that $\set{x} \constrS \sqrt x$.

This shows that $\forall x:\R\ (x > 0 \imp \set{x} \constrS \sqrt x)$, as
required.

However, $\constrs$ is the minimum relation satisfying the defining clauses,

so $\forall A\ \forall x\ (A \constrs x \imp A \constrS x)$.

\medbreak

($\constrS \imp \constrs$)

Consider any set $A \subseteq \R$ and any $x:\R$ such that $A \constrS x$.

\ind Define $\R_s(A) \equiv \comp{y:\R}{A \constrs y}$,

\ind and note that $\R_s(A)$ is closed under $+,-,\times$ and inverse.

\ind So we may define a subfield $\Cal R_s(A) \equiv
(\R_s(A),=',\apart',<',\le',0,1,+',-',\times')$ of $\Cal R$, where
$=',\apart',<',\le',+',-',\times'$ are the restrictions of the usual
$=,\apart,<,\le,+,-,\times$ to $\R_s(A)$.

\ind $\Cal R_s(A)$ is also full and has positive square roots, with $A \subseteq
\R_s(A)$.

\ind Thus since $A \constrS x$ this implies $x:\R_s(A)$,

\ind i.e., $A \constrs x$.

This shows that $\forall A\ \forall x\ (A \constrS x \imp A \constrs x)$.

Thus the two definitions of $\constrJ$ are equivalent. \qed }

\theorem 8.27. $\forall A\subseteq\R\ \forall x:\R\ (A \constrH x \imp
A \constrJ x)$

\indentedlayout{

\proof

The relation $\constrJ$ satisfies all the defining clauses of $\constrH$, in
particular,
$$ \forall x,y\ (x \apart 0 \imp x^2+y^2 > 0 \imp \set{x,y} \constrJ x^2+y^2
\constrJ \sqrt{x^2+y^2}). $$

However, $\constrH$ is the minimum such relation,

so $\forall A\subseteq\R\ \forall x\ (A \constrH x \imp A \constrJ x)$. \qed }

\defn Extend this new constructibility relation to sets, as in \S8.3:
$$ \forall A,B \subseteq \R \qquad
A \constrJ B \iff \forall x:B\ A \constrJ x, \qquad
A \equivJ B \iff A \constrJ B \and A \constrJ B. $$

\theorem 8.28. For any $A,B,C,D \subseteq \R$, if $A \constrJ B$ and $B \cup C
\constrJ D$ then $A \cup C \constrJ D$.

\indentedlayout{

\proof This follows immediately from definition~2 of $\constrJ$. \qed }

\theorem 8.29.

\item{(i)} $\forall A,B\subseteq\R\ (A \constrH B \imp A \constrJ B)$

\item{(ii)} $\forall A,B\subseteq\R\ (A \equivH B \imp A \equivJ B)$

\indentedlayout{

\proof

(i) follows from theorem~8.27.

(ii) follows from part~(i). \qed }

\subhead{8.6. Geometric constructions using compasses}
The \i{compasses axiom} is the following statement.

\smallskip

\item{(CA)} $\forall^\# a',c'\ \forall^\# b',c''\ \forall^\text{cl} a,b,d\ (
\seg{a'}{c'} \shorter \seg{b'}{c''} + \seg ab \and \seg{b'}{c''}
\shorter \seg{a'}{c'} + \seg ab \imp
\exists c\ (c \simapart_{ab,abd} d \and
\seg{a'}{c'} \cong \seg ac \and \seg{b'}{c''} \cong \seg bc))$

\medskip\f
This is an axiom about congruence, and so could have been added to the
definition of an incidence-order-congruence geometry, but was not. We shall
assume it later in this section, when explicitly stated. The following theorem
shows the uniqueness of the point $c$ and the converse of the axiom.

\theorem 8.30.

\item{(i)} $\forall^\# a',c'\ \forall^\# b',c''\ \forall^\text{cl} a,b,d\
\exists^{\le1} c\ (c \simapart_{ab,abd} d \and
\seg{a'}{c'} \cong \seg ac \and \seg{b'}{c''} \cong \seg bc)$

\item{(ii)} $\forall^\# a',c'\ \forall^\# b',c''\ \forall^\text{cl} a,b,d\ (
\exists c\ (c \simapart_{ab,abd} d \and
\seg{a'}{c'} \cong \seg ac \and \seg{b'}{c''} \cong \seg bc) \imp
\seg{a'}{c'} \shorter \seg{b'}{c''} + \seg ab \and \seg{b'}{c''}
\shorter \seg{a'}{c'} + \seg ab)$

\indentedlayout{

\proof

(i)

Consider any separate points $a',c'$, any separate points $b',c''$, any
contralinear points $a,b,d$, and any points $c_1,c_2$ such that $c_1,c_2
\simapart_{ab,abd} d$ and $\seg{a'}{c'} \cong \seg a{c_1},\seg a{c_2}$ and
$\seg{b'}{c''} \cong \seg b{c_1},\seg b{c_2}$.

\ind Then $c_1 \out ab$, i.e., $a,b,c_1$ are contralinear,

\ind so by theorem~4.15(iii) $\exists!c\ (c \simapart_{ab,abd} d \and \seg
a{c_1} \cong \seg ac \and \seg b{c_1} \cong \seg bc)$.

\ind But $c_1$ and $c_2$ both satisfy these conditions, so $c_1=c_2$.

This shows that $\forall^\# a',c'\ \forall^\# b',c''\ \forall^\text{cl} a,b,d\
\exists^{\le1} c\ (c \simapart_{ab,abd} d \and \seg{a'}{c'} \cong \seg ac \and
\seg{b'}{c''} \cong \seg bc)$.

\medbreak

(ii)

Consider any separate points $a',c'$, any separate points $b',c''$, and any
contralinear points $a,b,d$, such that $\exists c\ (c \simapart_{ab,abd} d \and
\seg{a'}{c'} \cong \seg ac \and \seg{b'}{c''} \cong \seg bc)$.

\ind Choose such a point $c$.

\ind Then $c \out ab$, so $b \out ac$ and $a \out bc$,

\ind so by theorem~2.40(i) $b \out \seg ac$ and $a \out \seg bc$,

\ind so by theorem~4.96(v) and theorem~4.94(iv,i) $\seg{a'}{c'} \cong \seg ac
\shorter \seg ab + \seg bc \cong \seg ab + \seg{b'}{c''} \cong \seg{b'}{c''}
+ \seg ab$,

\ind and similarly $\seg{b'}{c''} \cong \seg bc
\shorter \seg ba + \seg ac \cong \seg ab + \seg{a'}{c'} \cong \seg{a'}{c'}
+ \seg ab$.

This shows that $\forall^\# a',c'\ \forall^\# b',c''\ \forall^\text{cl} a,b,d\ (
\exists c\ (c \simapart_{ab,abd} d \and \seg{a'}{c'} \cong \seg ac \and
\seg{b'}{c''} \cong \seg bc) \imp \seg{a'}{c'} \shorter \seg{b'}{c''} + \seg ab
\and \seg{b'}{c''} \shorter \seg{a'}{c'} + \seg ab)$. \qed }

\theorem 8.31. If the ordered field of directed vector ratios $\Cal R$
has positive square roots then

\item{(i)} the compasses axiom holds,

\item{(ii)} $\forall^\# a',c'\ \forall^\# b',c''\ \forall^\text{cl} a,b,d\
\forall c\ (c \simapart_{ab,abd} d \and \seg{a'}{c'} \cong \seg ac \and
\seg{b'}{c''} \cong \seg bc \imp \newline
NC(\set{a',c',b',c'',a,b,d}) \constrJ NC(\set c))$.

\medskip\f
(Note that this applies to every complete Archimedean Euclidean
incidence-order-congruence geometry $\G$, since in that case by theorem~6.2 and
theorem~7.41(ii) $\Cal R$ is Archimedean and Cauchy-complete, so by 
theorem~0.40 it is isomorphic to the ordered field of real numbers, so it has 
positive square roots.)

\indentedlayout{

\proof

Suppose $\R$ has positive square roots.

\ind Recall that $\IOCG(\Cal R) \equiv \iocgeom{_0}$, as defined in \S0.22.

\ind Recall that we have an isomorphism $f:\G\to\IOCG(\Cal R)$ that, when
restricted to points, is the coordinate function for the chosen coordinate
frame.

\ind Consider any separate points $a',c'$, any separate points $b',c''$, and
any contralinear points $a,b,d$ (in $\G$), such that $\seg{a'}{c'} \shorter
\seg{b'}{c''} + \seg ab$ and $\seg{b'}{c''} \shorter \seg{a'}{c'} + \seg ab$.

\iind By theorem~4.44(i) choose the line $m \liesin abd$ such that
$ab \perp_a m$.

\iind By theorem~8.9(i) $\set{abd,ab,a} \constr m$.

\iind By theorem~8.4(ii) construct a point $d^*_1 \from m$ such that $d^*_1
\apart a$ and $\set m \constr d^*_1$,

\iind and construct the point $d^*_2 \equiv C_2(d^*_1,a,d^*_1,a)$, giving
$\B(d^*_1,a,d^*_2)$.

\iind Then $d^*_1,d^*_2 \in m \liesin abd$,

\iind and $ab \meets_a m$, so $d^*_1,d^*_2 \out ab$, so $d^*_1
\simapart_{ab,abd} d^*_2$,

\iind so $d^*_1;d^*_2 \sim_{ab,abd} d$.

\iind Choose the point $d^*$ as $d^*_1$ or $d^*_2$, such that
$d^* \sim_{ab,abd} d$.

\iind Thus $d^* \in abd$ and $d^* \out ab$, so $abd = abd^*$,

\iind so $\set{a,b,d} \constr abd, ab, m, d^*_1, d^*_2, d^*$.

\iind Define triples $u = f(a)$ and $v = f(b)-f(a)$ and $w = f(d^*)-f(a)$ in
$\R^3$.

\iind Note that $v,w\apart \0$,

\iind but by theorem~5.58(i) and theorem~5.53(ii) $v \cdot w = \vec ab \cdot
\vec a{d^*} = 0$.

\iind By theorem~3.68(i) $v \propapart w$,

\iind so by theorem~0.52(iv) $(v,w)$ is linearly independent:

\iind this means $\forall x,y:\R\ (x \apart 0 \OR y \apart 0 \imp xv+yw \apart
\0)$,

\iind and hence $\forall x,y,x',y':\R\ (x \apart x' \OR y \apart y' \imp xv+yw
\apart x'v+y'w)$.~(1)

\iind Now define $A \equiv \norm{f(c')-f(a')}$ and $B \equiv
\norm{f(c'')-f(b')}$ in $\R$.

\iind By hypothesis $\seg{a'}{c'} \shorter \seg{b'}{c''} + \seg ab$,

\iind so by theorem~7.30(i,ii) $f_*(\seg{a'}{c'}) \shorter_0
f_*(\seg{b'}{c''} + \seg ab) \equiv f_*(\seg{b'}{c''}) + f_*(\seg ab)$,

\iind so by theorem~4.144(i,ii) $\norm{f_*(\seg{a'}{c'})}
< \norm{f_*(\seg{b'}{c''}) + f_*(\seg ab)} = \norm{f_*(\seg{b'}{c''})} +
\norm{f_*(\seg ab)}$,

\iind i.e., $\norm{f(c')-f(a')} < \norm{f(c'')-f(b')} + \norm{f(b)-f(a)}$,

\iind i.e., $A < B + \norm v$.

\iind Similarly the hypothesis $\seg{b'}{c''} \shorter \seg{a'}{c'} + \seg ab$
implies $B < A + \norm v$.

\iind Thus $A - \norm v < B < A + \norm v$,

\iind so $A^2 - 2A\norm v + \norm v^2 < B^2 < A^2 + 2A\norm v + \norm v^2$,

\iind so $-2A\norm v - \norm v^2 < A^2-B^2 < 2A\norm v - \norm v^2$.

\iind Define $x \equiv \frac12\bigl(\frac{A^2 - B^2}{\norm v^2}+1\bigr) \,:\,
\R$.

\iind Then $-A < x\norm v < A$,

\iind so we may define $y \equiv -\sqrt{A^2 - x^2\norm v^2}\Big/\norm w
\,:\, \R$,

\iind and the point $c \equiv f\inv(u+xv+yw)$.

\iind By theorem~3.69(ii) $c \in abd$.

\iind Since $y < 0$, applying (1) gives $f(c) = u+xv+yw \apart u+w = f(d^*)$.

\iind Choose the point $e \equiv f\inv(tf(c)+(1-t)f(d^*))$, where $t \equiv
\frac1{1-y}:\R$.

\iind Then $0 < t < 1$,

\iind so by theorem~0.62(i) $\B_0(f(c),f(e),f(d^*))$,

\iind so by theorem~3.68(ii) $\B(c,e,d^*)$.

\iind Also $f(e) = tf(c)+(1-t)f(d^*) = t(u+xv+yw) + (1-t)(u+w) = u + txv$,

\iind so by theorem~3.67(ii) $e \in ab$,

\iind so since $d^* \out ab$ theorem~2.17(viii) gives $c \simapart_{ab,abd} d^*
\sim_{ab,abd} d$.

\iind Also $\norm{f(c)-f(a)}^2 = \norm{xv+yw}^2
= x^2 \norm v^2 + y^2 \norm w^2 = A^2 = \norm{f(c')-f(a')}^2$,

\iind and $\norm{f(c)-f(b)}^2 = \norm{(x-1)v+yw}^2
= (x-1)^2\norm v^2 + y^2\norm w^2 = A^2 -(2x-1)\norm v^2 = B^2 =
\norm{f(c'')-f(b')}^2$,

\iind i.e., $\seg{f(a')}{f(c')} \cong_0 \seg{f(a)}{f(c)}$ and
$\seg{f(b')}{f(c'')} \cong_0 \seg{f(b)}{f(c)}$,

\iind so $\seg{a'}{c'} \cong \seg ac$ and $\seg{b'}{c''} \cong \seg bc$.

\iind Now $NC(\set{a',c',b',c'',a,b,d}) =
\set{a'_1,a'_2,a'_3,c'_1,c'_2,c'_3,b'_1,b'_2,b'_3,\allowbreak
c''_1,\allowbreak c''_2,\allowbreak c''_3,\allowbreak a_1,\allowbreak
a_2,\allowbreak a_3,\allowbreak b_1,\allowbreak b_2,b_3,d_1,d_2,d_3}$, where
$f(a') = (a'_1,a'_2,a'_3)$ and $f(c') = (c'_1,c'_2,c'_3)$, etc., for
$a'_1,\ldots d_3:\R$. (Note that $b_1,b_2,b_3$ are not points of the coordinate
frame in this proof.)

\iind Also $NC(\set c) = (c_1,c_2,c_3)$, where $f(c) = (c_1,c_2,c_3)$, for
some $c_1,c_2,c_3:\R$.

\iind The triples $u,v,w$ have components
$a_1,a_2,a_3,v_1,v_2,v_3,w_1,w_2,w_3$, where $v_1, v_2, v_2, w_1, w_2, w_3: \R$.

\iind Then $\set{a'_1,a'_2,a'_3,c'_1,c'_2,c'_3} \constrJ A$ and
$\set{b'_1,b'_2,b'_3,c''_1,\allowbreak c''_2,\allowbreak c''_3} \constrJ B$

\iind and $\set{a_1,\allowbreak a_2,\allowbreak a_3,\allowbreak b_1,\allowbreak
b_2,b_3} \constrJ v_1,v_2,v_3$.

\iind Since $\set{a,b,d} \constr d^*$ theorem~8.25(i) gives
$NC(\set{a,b,d}) \constrH NC(\set{d^*})$,

\iind so $NC(\set{a,b,d}) \constrH w_1,w_2,w_3$,

\iind so $NC(\set{a',c',b',c'',a,b,d}) \constrJ \norm v^2, \norm w, x, y$.

\iind Now $f(c) = u+xv+yw$, so $\forall i:\set{1,2,3}\ c_i = a_i + xv_i +
yw_i$,

\iind so $NC(\set{a',c',b',c'',a,b,d}) \constrJ c_1,c_2,c_3$,

\iind i.e., $NC(\set{a',c',b',c'',a,b,d}) \constrJ \set{c_1,c_2,c_3} = NC(\set
c)$.

\iind This shows that $\exists c\ (c \simapart_{ab,abd} d \and
\seg{a'}{c'} \cong \seg ac \and \seg{b'}{c''} \cong \seg bc \and
NC(\set{a',c',b',c'',a,b,d}) \constrJ NC(\set c))$.

\ind This shows that $\forall^\# a',c'\ \forall^\# b',c''\ \forall^\text{cl}
a,b,d\ (\seg{a'}{c'} \shorter \seg{b'}{c''} + \seg ab \and \seg{b'}{c''}
\shorter \seg{a'}{c'} + \seg ab \imp \exists c\ (c \simapart_{ab,abd} d \and
\seg{a'}{c'} \cong \seg ac \and \seg{b'}{c''} \cong \seg bc \and
NC(\set{a',c',b',c'',a,b,d}) \constrJ NC(\set c)))$.~(2)

\ind This implies part~(i), the compasses axiom.

\ind For part~(ii), consider any separate points $a',c'$, any separate points
$b',c''$, any contralinear points $a,b,d$, and any point $c$, such that $c
\simapart_{ab,abd} d$ and $\seg{a'}{c'} \cong \seg ac$ and $\seg{b'}{c''} \cong
\seg bc$.

\iind By theorem~8.30(ii) $\seg{a'}{c'} \shorter \seg{b'}{c''} + \seg ab$ and
$\seg{b'}{c''} \shorter \seg{a'}{c'} + \seg ab$,

\iind so by (2) choose a point $c_0$ such that $c_0 \simapart_{ab,abd} d$ and
$\seg{a'}{c'} \cong \seg a{c_0}$ and $\seg{b'}{c''} \cong \seg b{c_0}$ and
$NC(\set{a',c',b',c'',a,b,d}) \constrJ NC(\set{c_0})$.

\iind By theorem~8.30(i) $c = c_0$,

\iind so $NC(\set{a',c',b',c'',a,b,d}) \constrJ NC(\set{c_0}) = NC(\set c)$.

\ind This shows that $\forall^\# a',c'\ \forall^\# b',c''\ \forall^\text{cl}
a,b,d\ \forall c\ (c \simapart_{ab,abd} d \and \seg{a'}{c'} \cong \seg ac \and
\seg{b'}{c''} \cong \seg bc \imp NC(\set{a',c',b',c'',a,b,d}) \constrJ NC(\set
c))$.

This proves the theorem. \qed }

\medbreak\f
From now on in this section assume the geometry $\G$ satisfies the compasses
axiom.

\defn Define a geometric construction function $C_3$ (\i{construction using
compasses}) as follows.

\blob For any separate points $a',c'$, any separate points $b',c''$, and any
contralinear points $a,b,d$, such that $\seg{a'}{c'} \shorter \seg{b'}{c''} +
\seg ab$ and $\seg{b'}{c''} \shorter \seg{a'}{c'} + \seg ab$, define
$C_3(a',c',b',c'',a,b,d)$ as the point $c$, given by the compasses axiom and
theorem~8.30(i), such that $c \simapart_{ab,abd} d$ and $\seg{a'}{c'} \cong \seg
ac$ and $\seg {b'}{c''} \cong \seg bc$.

\defn A point $a:\P$ is \i{constructible using $C_1,C_2,C_3$} from a set of
points $S \subseteq \P$ iff the relation $S \constrC a$ holds, where $\constrC$
is defined just like $\constrB$ except with one extra clause:
$$\eqalignno{
\forall^\# a',c'\ \forall^\# b',c''\ \forall^\text{cl} a,b,d\ (
&\seg{a'}{c'} \shorter \seg{b'}{c''} + \seg ab \and \seg{b'}{c''} \shorter
\seg{a'}{c'} +
\seg ab \imp
\cr
&\set{a',c',b',c'',a,b,d} \constrC C_3(a',c',b',c'',a,b,d)). &(6)
}$$

\medbreak\f
Next we extend this relation $\constrC$ to lines and planes as we did with
$\constrB$ in \S8.2.

\defn A point, line or plane $u:\PLP$ is \i{constructible using $C_1,C_2,C_3$}
from a set of points, lines and planes $S \subseteq \PLP$ iff the relation $S
\constrF u$ holds, where $\constrF$ is defined just like $\constr$ except with
the extra clause
$$\eqalignno{
\forall^\# a',c'\ \forall^\# b',c''\ \forall^\text{cl} a,b,d\ (
&\seg{a'}{c'} \shorter \seg{b'}{c''} + \seg ab \and \seg{b'}{c''} \shorter
\seg{a'}{c'} +
\seg ab \imp
\cr
&\set{a',c',b',c'',a,b,d} \constrF C_3(a',c',b',c'',a,b,d)). &(9)
}$$

\medskip\f
We also give a model-theoretic definition, which will turn out to be equivalent
to $\constrF$.

\defn A point, line or plane $u:\PLP$ is \i{constructible using compasses} from
a set of points, lines and planes $S \subseteq \PLP$, written $S \constrL u$,
iff, for every full Euclidean incidence-order-congruence subgeometry
$\G'\equiv\iocgeom{'}$ of $\G$ satisfying the compasses axiom, such that $S
\subseteq \P'\cup\L'\cup\Pl'$ and $a_0,b_1,b_2,b_3:\P'$, we have
$u:\P'\cup\L'\cup\Pl'$.

\theorem 8.32.

\item{(i)} $\forall S\subseteq\P\ \forall a:\P\ (S \constrB a \imp S \constrC
a)$

\item{(ii)} $\forall S\subseteq\PLP\ \forall u:\PLP\ (S \constrE u \imp S
\constrF u)$

\item{(iii)} $\forall S\subseteq\PLP\ \forall u:\PLP\ (S \constrD u \imp S
\constrL u)$

\indentedlayout{

\proof

(i)

$\constrC$ satisfies all the defining clauses of $\constrB$,

but $\constrB$ is the minimum such relation,

so $\forall S\subseteq\P\ \forall a:\P\ (S \constrB a \imp S \constrC a)$.

\medbreak

(ii)

$\constrF$ satisfies all the defining clauses of $\constrE$,

but $\constrE$ is the minimum such relation,

so $\forall S\subseteq\PLP\ \forall u:\PLP\ (S \constrE u \imp S \constrF u)$.

\medbreak

(iii) is immediate. \qed }

\medbreak\f
The next theorem shows that the relation between $\constrF$ and $\constrC$
precisely parallels the relation between $\constrE$ and $\constrB$ in
theorem~8.2.

\theorem 8.33.

\item{(i)} $\forall S \subseteq \PLP\ \forall a\ (S \constrF a \imp \forall T
\content S\ T \constrC a)$

\item{(ii)} $\forall S \subseteq \PLP\ \forall l\ (S \constrF l \imp \forall T
\content S\ \exists^\# a,b\from l\ T \constrC a,b)$

\item{(iii)} $\forall S \subseteq \PLP\ \forall P\ (S \constrF P \imp \forall T
\content S\ \exists^\text{cl} a,b,c\from P\ T \constrC a,b,c)$

\smallskip\f
or equivalently

\smallskip

\item{(iv)} $\forall S\subseteq\PLP\ \forall u:\PLP\ (S \constrF u \imp
\forall T \content S\ \exists c,d,e\ (\set{a_0,b_1,b_2,b_3,c,d,e} \content \set
u \and T \constrC c,d,e))$

\indentedlayout{

\proof

The equivalence of (i)$\and$(ii)$\and$(iii) to (iv) follows from the definition
of $\content$.

Define a relation $\constrstar$ between subsets of $\PLP$ and elements of $\PLP$
by
$$\eqalign{
&\forall S\subseteq\PLP\ \forall a\ (S \constrstar a \iff \forall T \content S\
T
\constrC a) \cr
&\forall S\subseteq\PLP\ \forall l\ (S \constrstar l \iff \forall T \content S\
\exists^\# a,b\from l\ T \constrC a,b) \cr
&\forall S\subseteq\PLP\ \forall P\ (S \constrstar P \iff \forall T \content S\
\exists^\text{cl} a,b,c\from P\ T \constrC a,b,c)
}$$
or equivalently
$$\eqalign{
\forall S\subseteq\PLP\ \forall u:\PLP\ (&S \constrstar u \iff \cr
&\forall T \content S\ \exists c,d,e\ (\set{a_0,b_1,b_2,b_3,c,d,e} \content \set
u \and T \constrC c,d,e)).
}$$
I shall show that $\constrstar$ satisfies the defining clauses (1--9) of
$\constrF$.

Theorem~8.2(iv) says $\forall S\subseteq\PLP\ \forall u\ (S \constrE u \imp
\newline \forall T \content S\ \exists c,d,e\ (\set{a_0,b_1,b_2,b_3,c,d,e}
\content \set u \and T \constrB c,d,e))$.

Theorem~8.32(i) says $\forall T\subseteq\P\ \forall a\ (T \constrB a \imp T
\constrC a)$.

Combining these gives $\forall S\subseteq\PLP\ \forall u\ (S \constrE u \imp S
\constrstar u)$.

This immediately verifies the clauses

$\forall u,v:\PLP\ (u=v \imp \set u \constrstar v)$~~(1)

$\emptyset \constrstar a_0,\quad \emptyset \constrstar b_1, \quad \emptyset
\constrstar b_2, \quad \emptyset \constrstar b_3$~~(4)

$\forall l\ \forall^\# a,b\from l\ \set{a,b} \constrstar l$~~(5)

$\forall P\ \forall^\text{cl} a,b,c \from P\ \set{a,b,c} \constrstar P$~~(6)

$\forall P\ \forall l\ (P \meets l \imp \set{P,l} \constrstar C_1(P,l))$~~(7)

$\forall^\#a,b\ \forall^\#c,d\ \set{a,b,c,d} \constrstar C_2(a,b,c,d)$.~~(8)

The clauses

$\forall S,T\subseteq\PLP\ \forall u,v:\PLP\ (S \constrstar u \and \set u \cup T
\constrstar v \imp S \cup T \constrstar v)$~~(2)

$\forall S,T\subseteq\PLP\ \forall u:\PLP\ (S \subseteq T \and S \constrstar u
\imp T \constrstar u)$~~(3)

are verified just as in theorem~8.2.

The final clause

$\forall^\# a',c'\ \forall^\# b',c''\ \forall^\text{cl} a,b,d\ ( \seg{a'}{c'}
\shorter \seg{b'}{c''} + \seg ab \and \seg{b'}{c''} \shorter \seg{a'}{c'} + \seg
ab \imp \set{a',c',b',c'',a,b,d} \constrstar C_3(a',c',b',c'',a,b,d))$~~(9)

is verified as follows.

Consider any separate points $a',c'$, any separate points $b',c''$, and any
contralinear points $a,b,d$, such that $\seg{a'}{c'} \shorter \seg{b'}{c''} +
\seg ab$ and $\seg{b'}{c''} \shorter \seg{a'}{c'} + \seg ab$.

\ind Consider any set of points $T \content \set{a',c',b',c'',a,b,d}$.

\iind Then $a',c',b',c'',a,b,d:T$,

\iind and $\set{a',c',b',c'',a,b,d} \constrC C_3(a',c',b',c'',a,b,d)$,

\iind so $T \constrC C_3(a',c',b',c'',a,b,d)$.

\ind This shows that $\forall T \content \set{a',c',b',c'',a,b,d}\ T \constrC
C_3(a',c',b',c'',a,b,d)$,

\ind i.e., $\set{a',c',b',c'',a,b,d} \constrstar C_3(a',c',b',c'',a,b,d)$.

This shows that $\forall^\# a',c'\ \forall^\# b',c''\ \forall^\text{cl} a,b,d\ (
\seg{a'}{c'} \shorter \seg{b'}{c''} + \seg ab \and \seg{b'}{c''} \shorter
\seg{a'}{c'} + \seg ab \imp \set{a',c',b',c'',a,b,d} \constrstar
C_3(a',c',b',c'',a,b,d))$.~~(9)

\medbreak

Thus $\constrstar$ satisfies all the defining clauses of $\constrF$,

but $\constrF$ is the minimum such relation,

so $\forall S\subseteq\PLP\ \forall u\ (S \constrF u \imp S \constrstar u)$,

which gives all parts of the theorem. \qed }

\medbreak

\defn A set $S \subseteq \PLP$ is \i{closed under $\constrF$} iff
$\forall u:\PLP\ (S \constrF u \imp u:S)$.

\theorem 8.34. For any set $S \subseteq \PLP$ closed under $\constrF$, $(S
\cap \P, S \cap \L, S \cap \Pl, \out', \B', \allowbreak \shorter')$ is a full
Euclidean incidence-order-congruence subgeometry of $\G$ satisfying the
compasses axiom, where $\out', \B', \shorter'$ are the restrictions of $\out,
\B, \shorter$ to $S \cap \P,S \cap \L,S \cap \Pl$.

\indentedlayout{

\def\claim#1#2{$\underline{\text{Claim #1: #2.}}$}

\proof

Consider any set $S \subseteq \PLP$ closed under $\constrF$.

\ind Define $\P' \equiv S \cap \P$ and $\L' \equiv S \cap \L$ and $\Pl' \equiv
S \cap \Pl$ and $\G' \equiv (\P',\L',\Pl',\out',\B',\shorter')$.

\ind As in theorem~8.16, for any geometric formula $A$, $A^S$ is the formula
relativised to $S$, i.e., all point quantifiers are restricted to $\P'$, all
line quantifiers to $\L'$, and all plane quantifiers to $\Pl'$.

\ind By theorem~8.32(ii) $S$ is also closed under $\constr$,

\ind so by theorem~8.16 $\G'$ is a full Euclidean incidence-order-congruence
subgeometry of $\G$.

\ind It just remains to verify that it satisfies the compasses axiom.

\ind By theorem~7.21 the inclusion function $i:\G'\to\G$ is a monomorphism of
incidence-order-congruence geometries.

\ind Consider any separate points $a',c':\P'$, any separate points
$b',c'':\P'$, and any points $a,b,d:\P'$ contralinear in $\G'$, such that
$\seg{a'}{c'} \shorter \seg{b'}{c''} + \seg ab$ and $\seg{b'}{c''} \shorter
\seg{a'}{c'} + \seg ab$.

\iind Then by theorem~7.7(iv) $a,b,d$ are contralinear in $\G$,

\iind and by theorem~7.17(ix) the meaning of the line segment sums
$\seg{b'}{c''} + \seg ab$ and $\seg{a'}{c'} + \seg ab$ is the same in $\G'$ as
in $\G$.

\iind Since $\G$ satisfies the compasses axiom construct the point $c \equiv
C_3(a',c',b',c'',a,b,d)$.

\iind Then $\set{a',c',b',c'',a,b,d} \constrF c$,

\iind so $S \constrF c$,

\iind so since $S$ is closed under $\constrF$ this gives $c:S$,

\iind so $c:\P'$.

\iind We have $c \simapart_{ab,abd} d$ and
$\seg{a'}{c'} \cong \seg ac$ and $\seg{b'}{c''} \cong \seg bc$,

\iind so by theorem~7.12(iii) $(c \simapart_{ab,abd} d)^S$,

\iind and thus $\exists c:\P'\ ((c \simapart_{ab,abd} d)^S \and
\seg{a'}{c'} \cong \seg ac \and \seg{b'}{c''} \cong \seg bc)$.

\ind This shows that $\forall^\# a',c':\P'\ \forall^\# b',c'':\P'\
\forall^\text{cl} a,b,d:\P'\ (
\seg{a'}{c'} \shorter \seg{b'}{c''} + \seg ab \and \seg{b'}{c''}
\shorter \seg{a'}{c'} + \seg ab \imp
\exists c:\P'\ ((c \simapart_{ab,abd} d)^S \and
\seg{a'}{c'} \cong \seg ac \and \seg{b'}{c''} \cong \seg bc))$,

\ind which is $(\forall^\# a',c'\ \forall^\# b',c''\ \forall^\text{cl} a,b,d\ (
\seg{a'}{c'} \shorter \seg{b'}{c''} + \seg ab \and \seg{b'}{c''} \shorter
\seg{a'}{c'} + \seg ab \imp \exists c\ (c \simapart_{ab,abd} d \and
\seg{a'}{c'} \cong \seg ac \and \seg{b'}{c''} \cong \seg bc)))^S$,

\ind i.e., $\G'$ satisfies the compasses axiom.

This proves the theorem. \qed }

\theorem 8.35.
$\forall S\subseteq\PLP\ \forall u:\PLP\ (S \constrF u \iff S \constrL u)$

\indentedlayout{

\proof

I shall show that the relation $\constrL$ satisfies all the defining clauses
(1--9) of $\constrF$.

Theorem~8.17(i--viii) say that $\constrD$ satisfies the defining clauses (1--8)
of $\constrE$.

Theorem~8.32(iii) says $\forall S\subseteq\PLP\ \forall u\ (S \constrD u \imp S
\constrL u)$.

Combining these verifies immediately the clauses

$\forall u,v:\PLP\ (u=v \imp \set u \constrL v)$~~(1)

$\emptyset \constrL a_0,\quad \emptyset \constrL b_1, \quad \emptyset \constrL
b_2, \quad \emptyset \constrL b_3$~~(4)

$\forall l\ \forall^\# a,b\from l\ \set{a,b} \constrL l$~~(5)

$\forall P\ \forall^\text{cl} a,b,c \from P\ \set{a,b,c} \constrL P$~~(6)

$\forall P\ \forall l\ (P \meets l \imp \set{P,l} \constrL C_1(P,l))$~~(7)

$\forall^\#a,b\ \forall^\#c,d\ \set{a,b,c,d} \constrL C_2(a,b,c,d)$.~~(8)

The clauses

$\forall S,T\subseteq\PLP\ \forall u,v:\PLP\ (S \constrL u \and \set u \cup T
\constrL v \imp S \cup T \constrL v)$~~(2)

$\forall S,T\subseteq\PLP\ \forall u:\PLP\ (S \subseteq T \and S \constrL u \imp
T \constrL u)$~~(3)

are immediate.

It just remains to verify the final clause,

$\forall^\# a',c'\ \forall^\# b',c''\ \forall^\text{cl} a,b,d\ ( \seg{a'}{c'}
\shorter \seg{b'}{c''} + \seg ab \and \seg{b'}{c''} \shorter \seg{a'}{c'} + \seg
ab \imp \set{a',c',b',c'',a,b,d} \constrL C_3(a',c',b',c'',a,b,d))$.~~(9)

Consider any separate points $a',c'$, any separate points $b',c''$, and any
contralinear points $a,b,d$ such that $\seg{a'}{c'} \shorter \seg{b'}{c''} +
\seg ab$ and $\seg{b'}{c''} \shorter \seg{a'}{c'} + \seg ab$.

\ind Then $C_3(a',c',b',c'',a,b,d) \equiv c$, where $c$ is the point such that
$c \simapart_{ab,abd} d$ and $\seg{a'}{c'} \cong \seg ac$ and $\seg {b'}{c''}
\cong \seg bc$.

\ind Consider any full Euclidean incidence-order-congruence subgeometry $\G'
\equiv \iocgeom{'}$ of $\G$ satisfying the compasses axiom, such that
$\set{a',c',b',c'',a,b,d} \subseteq \P'\cup\L'\cup\Pl'$ and
$a_0,b_1,b_2,b_3:\P'$.

\iind By theorem~7.21 the inclusion function $i:\G'\to\G$ is a monomorphism of
incidence-order-congruence geometries,

\iind so by theorem~7.7(iv) $a,b,d$ are contralinear in $\G'$, with $ab:\L'$ and
$abd:\Pl'$,

\iind and by theorem~7.17(ix) the meaning of the line segment sums
$\seg{b'}{c''} + \seg ab$ and $\seg{a'}{c'} + \seg ab$ is the same in $\G'$ as
in $\G$.

\iind Since $\G'$ satisfies the compasses axiom choose the point $c^*:\P'$ such
that $c^* \simapart_{ab,abd} d$ in $\G'$ and $\seg{a'}{c'} \cong' \seg a{c^*}$
and $\seg {b'}{c''} \cong' \seg b{c^*}$.

\iind By theorem~7.12(iii) $c^* \simapart_{ab,abd} d$ also in $\G$,

\iind and $\seg{a'}{c'} \cong \seg a{c^*}$ and $\seg {b'}{c''} \cong
\seg b{c^*}$,

\iind so by theorem~8.30(i) $c = c^*$,

\iind so, since $\G'$ is full, $c:\P'$.

\ind This shows that $\set{a',c',b',c'',a,b,d} \constrL c$.

This shows that $\forall^\# a',c'\ \forall^\# b',c''\ \forall^\text{cl} a,b,d\ (
\seg{a'}{c'} \shorter \seg{b'}{c''} + \seg ab \and \seg{b'}{c''} \shorter
\seg{a'}{c'} + \seg ab \imp \set{a',c',b',c'',a,b,d} \constrL
C_3(a',c',b',c'',a,b,d))$.~(9)

Thus $\constrL$ satisfies all the defining clauses of $\constrF$,

but $\constrF$ is the minimum such relation,

so $\forall S\subseteq\PLP\ \forall u\ (S \constrF u \imp S \constrL u)$.

For the converse, consider any set $S \subseteq \PLP$ and any point $u:\PLP$
such that $S \constrL u$.

\ind Define $S' \equiv \comp{u:\PLP}{S \constrF u}$.

\ind This set is closed under $\constrF$,

\ind so by theorem~8.34 define the full Euclidean incidence-order-congruence
subgeometry $\G' \equiv (S' \cap \P, S' \cap \L, S' \cap \Pl,\out', \B',
\shorter')$, satisfying the compasses axiom, where $\out', \B', \shorter'$ are
the restrictions of $\out, \B, \shorter$ to $S' \cap \P, S' \cap \L, S' \cap
\Pl$.

\ind Note that $S \subseteq S'$ and $a_0,b_1,b_2,b_3:S' \cap \P$,

\ind so since $S \constrL u$ this implies $u:S'$,

\ind i.e., $S \constrF u$.

This shows that $\forall S\subseteq\PLP\ \forall u\ (S \constrL u \imp S
\constrF u)$. \qed}

\defn Extend these new constructibility relations to sets on the right-hand
side, as in 8.2:
$$\eqalign{
&\forall S,T \subseteq \P \cr
&\forall S,T \subseteq \PLP \cr
&\forall S,T \subseteq \PLP \cr
}\ \eqalign{
S \constrC T &\iff \forall a:T\ S \constrC a, \cr
S \constrF T &\iff \forall u:T\ S \constrF u, \cr
S \constrL T &\iff \forall u:T\ S \constrL u,
}\ \eqalign{
S \equivC T &\iff S \constrC T \and T \constrC S \cr
S \equivF T &\iff S \constrF T \and T \constrF S \cr
S \equivL T &\iff S \constrL T \and T \constrL S.
}$$

\theorem 8.36.

\item{(i)} $\forall S,T,U,V \subseteq \PLP\ (S \constrF T \and T \cup U
\constrF V \imp S \cup U \constrF V)$

\item{(ii)} $\forall S,T,U,V \subseteq \PLP\ (S \constrL T \and T \cup U
\constrL V \imp S \cup U \constrL V)$

\indentedlayout{

\proof

(ii) is immediate.

(i) follows from (ii) by the equivalence of $\constrF$ and $\constrL$. \qed }

\theorem 8.37.

\item{(i)} $\forall S,T\subseteq\P\ \ (S \constrB T \imp S \constrC T)$

\item{(ii)} $\forall S,T\subseteq\PLP\ \ (S \constrE T \imp S \constrF T)$

\item{(iii)} $\forall S,T\subseteq\PLP\ \ (S \constrD T \imp S \constrL T)$

\item{(iv)} $\forall S,T\subseteq\P\ \ (S \equivB T \imp S \equivC T)$

\item{(v)} $\forall S,T\subseteq\PLP\ \ (S \equivE T \imp S \equivF T)$

\item{(vi)} $\forall S,T\subseteq\PLP\ \ (S \equivD T \imp S \equivL T)$

\indentedlayout{

\proof

(i) follows from theorem~8.32(i).

\smallbreak

(ii) follows from theorem~8.32(ii).

\smallbreak

(iii) follows from theorem~8.32(iii).

\smallbreak

(iv--vi) follow from parts~(i--iii) respectively. \qed }

\subhead{8.7. Relation between geometric constructibility using compasses and
numeric constructibility using square roots}

\theorem 8.38.

\item{(i)} $\forall S,T \subseteq \P\ (S \constrF T \iff NC(S) \constrJ NC(T))$

\item{(ii)} $\forall A,B \subseteq \R \ (A \constrJ B \iff PR(A) \constrF
PR(B))$

\indentedlayout{

\proof

The proof uses theorem~8.25 in some parts, and follows the proof of theorem~8.25
in other parts.

(i, left-to-right)

Define a relation $\constrstar$ between sets of points and points by
$$ \forall S \subseteq \P\ \forall a:\P\ (S \constrstar a \iff NC(S) \constrJ
NC(\set a)). $$

I shall begin by showing that $\constrstar$ satisfies the defining clauses
(1--6) of $\constrC$.

\smallbreak

First consider any set of points $S$ and any point $a$ such that $S \constr a$.

\ind Then $S \constr \set a$,

\ind so by theorem~8.25(i) $NC(S) \constrH NC(\set a)$,

\ind so by theorem~8.29(i) $NC(S) \constrJ NC(\set a)$,

\ind i.e., $S \constrstar a$.

This shows that $\forall S \subseteq \P\ \forall a\ (S \constr a \imp S
\constrstar a)$.

This immediately gives

$\forall a,b\ (a=b \imp \set a \constrstar b)$.~(1)

$\forall^\text{cl} a,b,c\ \forall^\# d,e\ (abc \meets de \imp \set{a,b,c,d,e}
\constrstar C_1(abc,de))$.~(4)

$\forall^\#a,b\ \forall^\#c,d\ \set{a,b,c,d} \constrstar C_2(a,b,c,d)$.~(5)

\smallbreak

As in the proof of theorem~8.25(i) we show

$\forall S,T\ \forall a,b\ (S \constrstar a \and \set a \cup T \constrstar b
\imp S \cup T \constrstar b)$.~(2)

$\forall S,T\ \forall a\ (S \subseteq T \and S \constrstar a \imp T \constrstar
a)$.~(3)

\smallbreak

Consider any separate points $a',c'$, any separate points $b',c''$, and any
contralinear points $a,b,d$, such that $\seg{a'}{c'} \shorter \seg{b'}{c''} +
\seg ab$ and $\seg{b'}{c''} \shorter \seg{a'}{c'} + \seg ab$.

\ind By theorem~8.31(ii) $NC(\set{a',c',b',c'',a,b,d}) \constrJ
NC(\set{C_3(a',c',b',c'',a,b,d)})$,

\ind i.e., $\set{a',c',b',c'',a,b,d} \constrstar C_3(a',c',b',c'',a,b,d)$.

This shows that $\forall^\# a',c'\ \forall^\# b',c''\ \forall^\text{cl} a,b,d\
(\seg{a'}{c'} \shorter \seg{b'}{c''} + \seg ab \and \seg{b'}{c''} \shorter
\seg{a'}{c'} + \seg ab \imp \set{a',c',b',c'',a,b,d} \constrstar
C_3(a',c',b',c'',a,b,d))$.~(6)

\smallbreak

Thus $\constrstar$ satisfies all the defining clauses (1--6) of $\constrC$.

But $\constrC$ is the minimum relation satisfying these clauses.

So $\forall S\subseteq\P\ \forall a\ (S \constrC a \imp S \constrstar a \iff
NC(S) \constrJ NC(\set a))$.

Now consider any set of points $S$ and any point $a$ such that $S \constrF a$.

\ind By theorem~8.33(i) $\forall T \content S\ T \constrC a$,

\ind so in particular $\set{a_0,b_1,b_2,b_3} \cup S \constrC a$,

\ind and, as just shown, this implies $NC(\set{a_0,b_1,b_2,b_3} \cup S)
\constrJ NC(\set a)$.

\ind But $NC(\set{a_0,b_1,b_2,b_3} \cup S) = \set{0,1} \cup NC(S)$ and
$\emptyset \constrJ 0,1$,

\ind so $NC(S) \constrJ NC(\set a)$.

This shows that $\forall S\subseteq\P\ \forall a\ (S \constrF a \imp NC(S)
\constrJ NC(\set a))$.

Hence $\forall S,T\subseteq\P\ (S \constrF T \iff \forall a:T\ S \constrF a \imp
\forall a:T\ NC(S) \constrJ NC(\set a) \iff NC(S) \constrJ NC(T))$, as required.

\medbreak

(ii, left-to-right)

\def\constrdag{\mathrel{\mapstochar\kern-1.5pt\mapsto^\dagger}}

Define a relation $\constrdag$ between sets of numbers and numbers by
$$ \forall A \subseteq \R\ \forall x:\R\ (A \constrdag x \iff PR(A) \constrF
PR(\set{x})). $$

I shall show that $\constrdag$ satisfies the defining clauses (1--9) of
$\constrJ$.

First consider any set $A \subseteq \R$ and any $x:\R$ such that $A \constrH x$.

\ind By theorem~8.25(ii) $PR(A) \constr PR(\set x)$,

\ind so by theorem~8.37(ii) $PR(A) \constrF PR(\set x)$,

\ind i.e., $A \constrdag x$.

This shows that $\forall A\subseteq\R\ \forall x:\R\ (A \constrH x \imp A
\constrdag x)$.

This immediately verifies the clauses

$\emptyset \constrdag 1$~~(1)

$\forall x,y\ (x=y \imp \set{x} \constrdag y)$~~(2)

$\forall x,y\ \set{x,y} \constrdag x+y$~~(5)

$\forall x\ \set{x} \constrdag -x$~~(6)

$\forall x,y\ \set{x,y} \constrdag xy$~~(7)

$\forall x\ (x \apart 0 \imp \set{x} \constrdag x\inv)$.~~(8)

The clauses

$\forall A,B\ \forall x,y\ (A \constrdag x \and \set{x} \cup B \constrdag y \imp
A \cup B \constrdag y)$~~(3)

$\forall A,B\ \forall x\ (A \subseteq B \and A \constrdag x \imp B \constrdag
x)$~~(4)

are proved as in theorem~8.25(ii).

For the final clause, consider any positive $x:\R$.

\ind Now $x \apart 1 \OR x \apart 4$,

\ind so in the former case choose $p \equiv 1,\ q \equiv 2$, and in the latter
case choose $p \equiv 4,\ q \equiv 4$,

\ind thus giving in both cases $x \apart p$ and $\bigl(\frac{x+p}q\bigr)^2 -
\bigl(\frac{x-p}q\bigr)^2 = x$.

\ind Now $\set x \constrH -1, -\frac{x-p}q, \frac{x-p}q, \frac{x+p}q$,

\ind which, as shown above, implies $\set x \constrdag -1, -\frac{x-p}q,
\frac{x-p}q, \frac{x+p}q$,

\ind i.e., $PR(\set x) \constrF PR(\set{-1}), \, PR(\set{-\frac{x-p}q}), \,
PR(\set{\frac{x-p}q}), \, PR(\set{\frac{x+p}q})$.

\ind Choose the points $g' \equiv f\inv(-1,0,0)$ and
$c \equiv f\inv\bigl(-\frac{x-p}q,0,0\bigr)$ and $c' \equiv
f\inv\bigl(\frac{x-p}q,0,0\bigr)$ and $d \equiv
f\inv\bigl(\frac{x+p}q,0,0\bigr)$.

\ind Then $c \apart c'$ and, since $\frac{x+p}q > 0$, $d \apart a_0$ (recall
that $\set{a_0,b_1,b_2,b_3}$ is the coordinate frame).

\ind Also $b_2 \out a_0b_1 = cc'$,

\ind so construct the point $e \equiv C_3(a_0,d,a_0,d,c,c',b_2)$, thus giving
$e \simapart_{cc',cc'b_2} b_2$ and $\seg{a_0}d \cong \seg ce$ and $\seg{a_0}d
\cong \seg{c'}e$ (note that the preconditions are satisfied since $\seg{a_0}d
\shorter \seg{a_0}d + \seg c{c'}$, by theorem~4.94(iii)).

\ind Then $e \out cc' = a_0b_1$, so $e \apart a_0$,

\ind and $\seg{f(a_0)}{f(d)} \cong_0 \seg{f(c)}{f(e)}$ and $\seg{f(a_0)}{f(d)}
\cong_0 \seg{f(c')}{f(e)}$,

\ind i.e., $\norm{f(d)-f(a_0)}^2 = \norm{f(e)-f(c)}^2 = \norm{f(e)-f(c')}^2$.

\ind Now $NC(\set e) = \set{e_1,e_2,e_3}$, where $f(e) = (e_1,e_2,e_3)$, for
some $e_1,e_2,e_3:\R$.

\ind Then $\bigl(\frac{x+p}q\bigr)^2 = \bigl(e_1+\frac{x-p}q\bigr)^2 + e_2^2 +
e_3^2 = \bigl(e_1-\frac{x-p}q\bigr)^2 + e_2^2 + e_3^2$.

\ind Subtraction gives $0 = 4e_1\bigl(\frac{x-p}q\bigr)$,

\ind so since $x \apart p$ this gives $0 = e_1$.

\ind Thus $x = \bigl(\frac{x+p}q\bigr)^2 - \bigl(\frac{x-p}q\bigr)^2 =
e_2^2 + e_3^2$.

\ind Construct the point $g \equiv C_2(g',a_0,a_0,e)$, giving $\B(g',a_0,g)$
and $\seg{a_0}g \cong \seg{a_0}e$,

\ind so $\B_0(f(g'),f(a_0),f(g))$ and $\seg{f(a_0)}{f(g)} \cong_0
\seg{f(a_0)}{f(e)}$,

\ind so $f(g')-f(a_0) \isosense f(a_0)-f(g)$ and $\norm{f(g)-f(a_0)}^2 =
\norm{f(e)-f(a_0)}^2$,

\ind so choose a number $t>0$ such $t(f(g')-f(a_0)) = f(a_0)-f(g)$.

\ind Then $f(g) = -tf(g') = (t,0,0)$ and $t^2 = \norm{f(g)}^2 =
\norm{f(e)}^2 = e_2^2+e_3^2 = x$,

\ind so $PR(\set t) = \set{g}$ and $t = \sqrt x$.

\ind By construction $PR(\set x) \constrF g',c,c',d,a_0,b_2,e,g$,

\ind so $PR(\set x) \constrF \set g = PR(\set{\sqrt x})$,

\ind i.e., $\set x \constrdag \sqrt x$.

This shows that $\forall x\ (x > 0 \imp \set x \constrdag \sqrt x)$.~(9)

\smallbreak

Thus $\constrdag$ satisfies the defining clauses (1--9) of $\constrJ$.

But $\constrJ$ is the minimum relation satisfying these clauses.

So $\forall A\subseteq\R\ \forall x:\R\ (A \constrJ x \imp A \constrdag x \iff
PR(A) \constrF PR(\set{x}))$.

Hence $\forall A,B\subseteq\R\ (A \constrJ B \iff \forall x:B\ A \constrJ x \imp
\forall x:B\ PR(A) \constrF PR(\set{x}) \iff PR(A) \constrF PR(B))$, as
required.

\medbreak

(i, right-to-left)

Consider any sets of points $S,T$ such that $NC(S) \constrJ NC(T)$.

\ind By theorem~8.24(i) $S \equivE PR(NC(S))$ and $T \equivE PR(NC(T))$,

\ind so by theorem~8.37(v) $S \equivF PR(NC(S))$ and $T \equivF PR(NC(T))$,

\ind so by part~(ii, left-to-right),
$S \equivF PR(NC(S)) \constrF PR(NC(T)) \equivF T$.

This shows that $\forall S,T\subseteq\P\ (NC(S) \constrJ NC(T) \imp S \constrF
T)$.

\medbreak

(ii, right-to-left)

Consider any sets $A,B \subseteq\R$ such that $PR(A) \constrF PR(B)$.

\ind By theorem~8.24(ii) $A \equivH NC(PR(A))$ and $B \equivH NC(PR(B))$,

\ind so by theorem~8.29(ii) $A \equivJ NC(PR(A))$ and $B \equivJ NC(PR(B))$,

\ind so by part~(i, left-to-right), $A \equivJ NC(PR(A))
\constrJ NC(PR(B)) \equivJ B$.

This shows that $\forall A,B\subseteq\R\ (PR(A) \constrF PR(B) \imp A \constrJ
B)$. \qed }

\subhead{8.8. Conclusion}
We are now in a position to prove that not every geometric construction can be
carried out using $C_1,C_2,C_3$, e.g., squaring a given circle, trisecting a
given angle, and doubling the volume of a given cube, and also that not every
geometric construction that can be carried out using $C_1,C_2,C_3$ can be
carried out using just $C_1,C_2$, and that the compasses axiom is not a
consequence of the axioms of Euclidean incidence-order-congruence geometry. This
is done by transforming the problem to one about construction of numbers. That
however involves the theory of number fields, which is beyond the scope of this
study.

\newpage

\bye